\documentclass[11pt,a4paper,reqno]{amsart}
\usepackage[T1]{fontenc}
\usepackage[utf8]{inputenc}
\usepackage{amsmath,amssymb,amsthm}
\usepackage[a4paper,margin=2.7cm]{geometry}
\usepackage{enumitem}
\usepackage{longtable}
\usepackage{tikz}
\usetikzlibrary{arrows.meta,calc,decorations.markings,decorations.pathmorphing,positioning,patterns}
\usetikzlibrary{decorations.pathreplacing,shapes.geometric,fit}
\usepackage[colorlinks=true,linkcolor=blue,citecolor=blue,urlcolor=blue]{hyperref}
\usepackage{refcount}

\theoremstyle{plain}
\newtheorem{theorem}{Theorem}[section]
\newtheorem{proposition}[theorem]{Proposition}
\newtheorem{lemma}[theorem]{Lemma}
\newtheorem{corollary}[theorem]{Corollary}
\newtheorem{maintheorem}{Theorem}

\theoremstyle{definition}
\newtheorem{definition}[theorem]{Definition}
\newtheorem{example}[theorem]{Example}

\theoremstyle{remark}
\newtheorem{remark}[theorem]{Remark}

\numberwithin{equation}{section}

\newcommand{\N}{\mathbb{N}}
\newcommand{\Z}{\mathbb{Z}}
\newcommand{\Q}{\mathbb{Q}}
\newcommand{\R}{\mathbb{R}}
\newcommand{\C}{\mathbb{C}}
\newcommand{\T}{\mathbb{T}}
\newcommand{\eps}{\varepsilon}

\newcommand{\DC}{D^{\C}}                       %
\newcommand{\Xz}{X_0}                          %
\newcommand{\cA}{\mathcal{A}}                  %
\newcommand{\fF}{\mathfrak{F}}                 %
\newcommand{\Ks}{K_\sigma}                     %
\newcommand{\Disc}{\overline{\mathbb{D}}}      %
\newcommand{\Sph}{S}                           %
\newcommand{\fH}{\mathfrak{H}}                 %
\newcommand{\cG}{\mathcal{G}}                  %
\newcommand{\cS}{\mathcal{S}}                  %
\newcommand{\cY}{\mathcal{Y}}                  %

\newcommand{\cL}{\mathcal{L}}                  %
\newcommand{\cT}{\mathcal{T}}                  %
\newcommand{\Sect}{C}                          %
\newcommand{\cZ}{\mathcal{Z}}                  %
\newcommand{\cN}{\mathcal{N}}                  %
\newcommand{\cO}{\mathcal{O}}                  %
\newcommand{\cE}{\mathcal{E}}                  %
\newcommand{\cP}{\mathcal{P}}                  %
\newcommand{\cK}{\mathcal{K}}                  %
\newcommand{\cV}{\mathcal{V}}                  %
\newcommand{\cU}{\mathcal{U}}                  %
\newcommand{\cC}{\mathcal{C}}                  %
\newcommand{\Ball}{\mathbb{B}}                 %
\newcommand{\inv}{\iota}                       %
\newcommand{\dvar}{\delta}                     %

\newcommand{\PP}{\mathbb{P}}                   %
\newcommand{\cQ}{\mathcal{Q}}                  %
\newcommand{\cF}{\mathcal{F}}                  %
\newcommand{\cB}{\mathcal{B}}                  %
\newcommand{\cI}{\mathcal{I}}                  %
\newcommand{\Sym}{\operatorname{Sym}}          %
\newcommand{\Smix}{\Sigma_{\mathrm{mix}}}      %
\newcommand{\cW}{\mathcal{W}}                  %
\newcommand{\seg}{\mathsf{e}}                  %
\newcommand{\cD}{\mathcal{D}}                  %
\newcommand{\Pol}{\mathsf{P}}                  %

\newcommand{\rot}{\rho}                        %
\newcommand{\aM}{\alpha}                       %
\newcommand{\cM}{\mathcal{M}}                  %
\newcommand{\fA}{\mathfrak{A}}                 %
\newcommand{\fM}{\mathfrak{M}}                 %
\newcommand{\Reg}{\mathcal{O}}                 %

\DeclareMathOperator{\dist}{dist}

\DeclareMathOperator{\id}{id}
\DeclareMathOperator{\Int}{int}
\DeclareMathOperator{\im}{Im}
\DeclareMathOperator{\re}{Re}
\DeclareMathOperator{\pr}{pr}
\DeclareMathOperator{\codim}{codim}
\DeclareMathOperator{\sign}{sign}
\DeclareMathOperator{\diag}{diag}

\makeatletter
\@ifundefined{ifoverview}{\newif\ifoverview}{}

\newcommand{\simp}{simplified}

\newcommand{\o@ifempty}[1]{%
  \if\relax\detokenize{#1}\relax\expandafter\@firstoftwo\else\expandafter\@secondoftwo\fi}

\ifoverview
  \newcommand{\OvFull}[2]{#1}
\else
  \newcommand{\OvFull}[2]{#2}
\fi
\newcommand{\ofF}{\OvFull{ of~\cite{Full}}{}}
\newcommand{\osection}{\OvFull{\section}{\subsection}}
\newcommand{\osubsection}{\OvFull{\subsection}{\subsubsection}}

\ifoverview
  \newcommand{\fulldef}[3]{%
    \expandafter\gdef\csname fr@#1\endcsname{#2}%
    \expandafter\gdef\csname fp@#1\endcsname{#3}}
  \newcommand{\fnum}[1]{\@ifundefined{fr@#1}%
    {\textbf{??}\typeout{OVERVIEW: undefined full-text label #1}}%
    {\csname fr@#1\endcsname}}
  \newcommand{\fpage}[1]{\ifcsname fp@#1\endcsname\csname fp@#1\endcsname\else 0\fi}
\else
  \newcommand{\fnum}[1]{\textup{\ref{#1}}}
  \newcommand{\fpage}[1]{\getpagerefnumber{#1}}
\fi
\newcommand{\opages}[2]{\fpage{#1}--\the\numexpr\fpage{#2}-1\relax}
\newcommand{\olength}[2]{\the\numexpr\fpage{#2}-\fpage{#1}\relax}

\ifoverview
  \newcommand{\FT}[2]{\cite[#1~\fnum{#2}]{Full}}
  \newcommand{\FTn}[2]{\cite[#1~\fnum{#2}]{Full}}
  \newcommand{\FTs}[1]{\cite[#1]{Full}}
  
  \newcommand{\oC}[1]{\ref{oC#1}}
  \newcommand{\oQ}[1]{\ref{oQ#1}}
  \newcommand{\oO}[1]{\textup{(O#1)}}
\else
  \newcommand{\FT}[2]{\textup{(}#1~\fnum{#2}\textup{)}}
  \newcommand{\FTn}[2]{#1~\fnum{#2}}
  \newcommand{\FTs}[1]{\textup{(}#1\textup{)}}
  
  \newcommand{\oC}[1]{\ref{C#1}}
  \newcommand{\oQ}[1]{\ref{Q#1}}
  \newcommand{\oO}[1]{\ref{O#1}}
\fi

\newcommand{\odef}[3]{%
  \expandafter\gdef\csname ow@#1\endcsname{#2}%
  \expandafter\gdef\csname os@#1\endcsname{#3}}
\newcommand{\odefone}[3]{\odef{#1}{#2}{#2~\fnum{#3}}}
\newcommand{\o@check}[1]{\@ifundefined{os@#1}%
  {\PackageError{outline}{The statement `#1' is not in the table of outline-macros.tex}{}}{}}
\newcommand{\o@note}{}
\newcommand{\o@head}{}
\newcommand{\o@env}{}
\ifoverview
  \newcommand{\oref}[1]{\o@check{#1}\csname ow@#1\endcsname~\textup{\ref{#1}}}
  \newenvironment{ostat}[4]{%
    \o@check{#2}%
    \def\o@env{#1}%
    \def\o@note{\o@ifempty{#3}{}{#3; }\cite[\csname os@#2\endcsname]{Full}\o@ifempty{#4}{}{, #4}}%
    \csname\o@env\endcsname[\o@note]\label{#2}}%
   {\csname end\o@env\endcsname}
\else
  \newcommand{\oref}[1]{\o@check{#1}\csname os@#1\endcsname}
  \theoremstyle{plain}
  \newtheorem*{o@q@plain}{\o@head}
  \theoremstyle{definition}
  \newtheorem*{o@q@definition}{\o@head}
  \theoremstyle{remark}
  \newtheorem*{o@q@remark}{\o@head}
  \theoremstyle{plain}
  \def\o@style@theorem{plain}
  \def\o@style@proposition{plain}
  \def\o@style@lemma{plain}
  \def\o@style@corollary{plain}
  \def\o@style@definition{definition}
  \def\o@style@remark{remark}
  \newenvironment{ostat}[4]{%
    \o@check{#2}%
    \edef\o@env{o@q@\csname o@style@#1\endcsname}%
    \def\o@head{\csname os@#2\endcsname}%
    \o@ifempty{#3#4}%
      {\csname\o@env\endcsname}%
      {\def\o@note{#3\o@ifempty{#3}{}{\o@ifempty{#4}{}{; }}#4}%
       \csname\o@env\endcsname[\o@note]}}%
   {\csname end\o@env\endcsname}
\fi
\makeatother

\odefone{def:o-chart}{Definition}{def:chart}
\odefone{thm:o-reduction}{Theorem}{thm:reduction}
\odefone{thm:o-verification}{Theorem}{thm:verification}
\odef{def:o-fold}{Definition}{Definitions~\fnum{def:regular} and~\fnum{def:fold}}
\odef{lem:o-edge}{Lemma}{Lemmas~\fnum{lem:edge} and~\fnum{lem:edge-fold}}
\odefone{def:o-class}{Definition}{def:class}
\odef{thm:o-class}{Theorem}{Theorem~\fnum{thm:class} and Proposition~\fnum{prop:class}}
\odefone{def:o-route}{Definition}{def:route}
\odefone{thm:o-routes}{Theorem}{thm:routes}
\odef{thm:o-hyp}{Theorem}{Theorem~\fnum{thm:hyp} and Proposition~\fnum{prop:edge-graph}}
\odef{thm:o-models}{Theorem}{Theorems~\fnum{thm:active} and~\fnum{thm:wall}}
\odef{thm:o-prep}{Theorem}{Theorems~\fnum{thm:prep-three} and~\fnum{thm:prep-higher}}
\odefone{def:o-chain}{Definition}{def:dyn-link}
\odef{thm:o-orbit}{Theorem}{Theorems~\fnum{thm:dyn-orbit} and~\fnum{thm:ch-orbit}}
\odefone{thm:o-kam}{Theorem}{thm:ring-kam}
\odefone{thm:o-links}{Theorem}{thm:ps-links}
\odefone{thm:o-edges}{Theorem}{thm:edges-chain}
\odefone{thm:o-route-chains}{Theorem}{thm:nodes-chains}
\odef{thm:o-tuned}{Theorem}{Theorems~\fnum{thm:ft-circle} and~\fnum{thm:ft-ring}}
\odef{thm:o-energy}{Theorem}{Theorems~\fnum{thm:fe-energy} and~\fnum{thm:fo-C1}}
\odef{thm:o-transfer}{Theorem}{Theorems~\fnum{thm:fo-transfer} and~\fnum{thm:fp-transfer}}
\odefone{thm:o-C2}{Theorem}{thm:fo-main}
\odefone{thm:o-vi}{Theorem}{thm:vi-main}
\odefone{def:o-rc}{Definition}{def:rc-chart}
\odefone{prop:o-joint}{Proposition}{prop:rc-joint}
\odefone{prop:o-cover}{Proposition}{prop:rc-cover}

\makeatletter

\newcommand{\part@numberline}[1]{\noindent{\Large #1\par}\nobreak\vskip.6\linespacing}
\renewcommand{\part}{\clearpage\thispagestyle{plain}\vspace*{\linespacing}%
  \@startsection{part}{0}\z@{\linespacing\@plus\linespacing}{2\linespacing}%
  {\normalfont\LARGE\bfseries\centering
   \def\@secnumfont{\bfseries}\let\@secnumpunct\@empty\let\@hangfrom\part@numberline}}
\makeatother

\title[The Arnold diffusion conjecture for analytic systems]{The Arnold Diffusion Conjecture for Generic Analytic
Hamiltonian Systems with Three or More Degrees of Freedom}

\author{Aleksandr Gulkanov}
\makeatletter
\g@addto@macro\@setauthors{{\centering\small
  Applied Physics, Rice University, 6100 Main St., Houston, Texas 77005, USA\par
  E-mail: \href{mailto:Aleksandr.Gulkanov@rice.edu}{Aleksandr.Gulkanov@rice.edu}\par}}
\makeatother
\date{}

\begin{document}

\begin{abstract}
We consider real-analytic Hamiltonians $H_0(p)+\eps H_1(\theta,p,\eps)$ on
$\T^n\times D$, $n\ge 3$, where $D\subset\R^n$ is a bounded domain of actions. For $H_0$ in an
open dense set of a Banach space of analytic functions, with no convexity assumption, and for
$H_1$ in a residual set of a Banach space of analytic families, we prove that for every
sufficiently small $\eps\neq 0$ there is an orbit which passes from a prescribed neighbourhood of
one unperturbed torus to a prescribed neighbourhood of any other torus lying on the same connected
component of a level set of $H_0$. The same holds for a residual set of perturbations not
depending on $\eps$, and for a residual set of pairs $(H_0,H_1)$.
\end{abstract}

\maketitle
\tableofcontents

\part{Statement of the results and the reduction}\label{part:statement}

\section{Introduction}\label{sec:intro}

\subsection{The problem}\label{ss:intro-problem}
We consider Hamiltonian systems which are close to integrable ones: the Hamiltonian is
\begin{equation}\label{eq:intro-H}
 H_\eps(\theta,p)=H_0(p)+\eps\,H_1(\theta,p,\eps),\qquad(\theta,p)\in\T^n\times D ,
\end{equation}
where $D\subset\R^n$ is a domain of actions, $\theta$ are angles and $\eps$ is a small
parameter. For $\eps=0$ the actions are constant along every solution, and the phase space
is filled by the invariant tori\/ $\T^n\times\{p\}$. For small $\eps\ne0$ and a
nondegenerate $H_0$ most of these tori survive, slightly deformed, by the theory of
Kolmogorov, Arnold and Moser \cite{Kolmogorov54,Arnold63,Moser62}. If $n=2$ and $H_0$ is
isoenergetically nondegenerate, the surviving tori have dimension two and divide the
three-dimensional energy levels, so the actions of all the orbits stay close to their
initial values for all times. If $n\ge3$, the tori do not divide the energy levels, and
nothing prevents the orbits which start in the gaps between them from travelling far.

That this does happen was discovered by Arnold \cite{Arnold64}, who constructed an example
in which the actions of some orbits change by a quantity of order one for arbitrarily
small values of the parameter, and who expressed the belief that the mechanism of the
example is present in the general case. The phenomenon is now called \emph{Arnold
diffusion}. In \cite[Section~1.8]{Arnold94} the conjecture is stated as follows: for a
generic analytic Hamiltonian of the form \eqref{eq:intro-H} with more than two degrees of
freedom, and for any two tori $p=p'$, $p=p''$ which lie on one connected level surface of
$H_0$ in the space of the actions, there is an orbit which connects an arbitrarily small
neighbourhood of the first torus with an arbitrarily small neighbourhood of the second
one, provided that $\eps\ne0$ is small enough. The motion along such orbits is extremely
slow: by the theorem of Nekhoroshev \cite{Nekhoroshev77}, for analytic systems with a
steep integrable part the time during which the actions can change by a quantity of order
one is exponentially large with respect to a power of $1/|\eps|$.

The purpose of this paper is to prove this conjecture, in the following form.

\subsection{The results}\label{ss:intro-results}
The precise statements are Theorems~\ref{thm:A}, \ref{thm:B} and~\ref{thm:C} of
Section~\ref{sec:setting}; here we describe them informally. Let $n\ge3$, and let $D$ be
a bounded open subset of\/ $\R^n$. We fix a complex neighbourhood of the closure of $D$
and consider three Banach spaces of real-analytic functions with the norms of the uniform
convergence on fixed complex domains: the space\/ $\Xz$ of the integrable parts $H_0$; the
space\/ $\cA_\sigma$ of the perturbations which do not depend on the parameter, analytic
in a strip of width $\sigma$ around\/ $\T^n\times\overline D$; and the space\/
$\fF_{\sigma,R}$ of the families $G(\theta,p,\eps)$, analytic also in $\eps$ in the disc of
radius $R$.

\emph{There is an open dense set\/ $\fH\subset\Xz$ of integrable parts such that for
every $H_0\in\fH$ and all $\sigma,R>0$ the following holds for all the families $G$ of a
dense $G_\delta$ subset of\/ $\fF_{\sigma,R}$. For any two points $p_1$, $p_2$ of one
connected component of a level set of $H_0$ in $D$ and any neighbourhoods $V_1$, $V_2$ of
the tori\/ $\T^n\times\{p_1\}$, $\T^n\times\{p_2\}$ there is $\eps_0>0$ such that for
every $\eps$ with $0<|\eps|<\eps_0$ the system with the Hamiltonian
$H_0+\eps G(\cdot,\cdot,\eps)$ has an orbit which passes from $V_1$ to $V_2$.} This is
Theorem~\ref{thm:A}. It contains a refinement: the dependence of the perturbation on the
parameter, that is, the coefficients of all the positive powers of $\eps$ in $G$, may be
prescribed arbitrarily, and then the conclusion holds for a dense $G_\delta$ set of the
terms $G(\cdot,\cdot,0)$. Theorem~\ref{thm:B} asserts the same for the perturbations
$\eps u(\theta,p)$ which do not depend on the parameter, for $u$ in a dense $G_\delta$
subset of the unit sphere of\/ $\cA_\sigma$. Theorem~\ref{thm:C} is the joint version:
the pairs $(H_0,G)$ with this property form a residual subset of the product of the
spaces.

The class\/ $\fH$ is defined by finitely many conditions on the jets of $H_0$ of a
bounded order and on its critical values \textup{(}Definition~\ref{def:class}\textup{)}. No convexity is assumed.
The solution exists for \emph{every} sufficiently small $\eps$ of either sign, and not
only for a sequence of values of the parameter or outside an exceptional set of values.
The points $p_1$, $p_2$ may lie on a critical level of $H_0$.

\subsection{The formulation of Arnold}\label{ss:intro-arnold}
We compare the statement with that of \cite[Section~1.8, Conjecture~1]{Arnold94}.
\begin{enumerate}[label=\textup{(\arabic*)},leftmargin=*]
\item \emph{The form of the system.} The Hamiltonian \eqref{eq:intro-H} is that of the
conjecture: the perturbation is allowed to depend on $\eps$, the number of degrees of
freedom is greater than two, and $\eps\ne0$ is small. We write the angles with the period
one; the passage to the period $2\pi$ changes the time by a constant factor
\textup{(}Section~\ref{ss:phase}\textup{)}.
\item \emph{The domain.} We work on a bounded domain $D$ of actions, and the two tori are
taken on one connected component of the intersection of a level of $H_0$ with $D$. The
restriction to one component is necessary: Example~\ref{ex:components} shows that two
tori on one level of $H_0$ which lie on different components cannot, in general, be
connected. On a bounded domain the connectedness is understood inside $D$, so a level
which is connected in\/ $\R^n$ may split into several components in $D$; the case of
unbounded domains is not considered.
\item \emph{Genericity.} The conjecture speaks of generic analytic systems and does not
specify a topology. We fix Banach spaces of functions which are analytic on given complex
domains; the domain for $H_0$ is fixed before the class\/ $\fH$, and the width $\sigma$
and the radius $R$ before the residual set of the perturbations. The class\/ $\fH$ is open
and dense; it is described without reference to the perturbations and does not depend on
$\sigma$ and $R$. The set of the admissible perturbations is a dense $G_\delta$ which
depends on $H_0$; Theorem~\ref{thm:C} is the joint version. We make no claim about spaces
of germs with variable domains, and none about the measure of the exceptional sets.
\item \emph{The energy.} The Hamiltonian is constant along the orbit which we find, but
its value is not prescribed: it is chosen in the course of the proof and depends on
$\eps$. The conjecture does not prescribe it either.
\item \emph{The paper of 1964.} In \cite{Arnold64} the instability is exhibited in an
example with two degrees of freedom and a perturbation which is periodic in time. Such a
system is equivalent to an autonomous one with three degrees of freedom whose integrable
part is linear in the action conjugate to the time. Integrable parts of this kind do not
satisfy condition \ref{H2} of Definition~\ref{def:class}, so they do not belong to\/
$\fH$: the theorems of this paper concern autonomous systems with a generic integrable
part, as in \cite{Arnold94}, and do not cover perturbations which are periodic in time.
\end{enumerate}

\subsection{Earlier results}\label{ss:intro-history}
The literature on Arnold diffusion is large, and we mention only the works which are
closest to the subject of this paper; more complete accounts can be found in the
introductions of \cite{BKZ16,KZ20}.

Following \cite{ChierchiaGallavotti94}, one distinguishes the \emph{a priori unstable}
systems, in which the unperturbed system already has a hyperbolic invariant object with
its separatrices, from the \emph{a priori stable} ones, in which the unperturbed system
is integrable in the sense of \eqref{eq:intro-H}; the conjecture concerns the second
case. For a priori unstable systems the existence of diffusing orbits was established by
several methods, among them \cite{ChengYan04,Treschev04,DLS06,Bernard08}.

For a priori stable systems with a strictly convex integrable part and for perturbations
which are typical in classes of finitely differentiable functions, the existence of
diffusion was announced by Mather \cite{Mather04}, for time-periodic systems with two
degrees of freedom and for autonomous systems with three degrees of freedom. Proofs for
time-periodic systems with two degrees of freedom were given by Kaloshin and Zhang
\cite{KZ20} and by Cheng \textup{(}see \cite{Cheng17} and the references given
there\textup{)}; see also \cite{Marco16} for autonomous systems with three degrees of
freedom. In higher dimensions, \cite{BKZ16} establishes a form of diffusion along one
resonance for time-periodic systems, and \cite{ChengXue15} treats autonomous convex
systems with any number $n\ge3$ of degrees of freedom. In these works the genericity is
understood in the sense which Mather calls cusp-residual: roughly, the direction of the
perturbation is generic, and its size is small depending on the direction.
Theorem~\ref{thm:B} is a statement of this form in a space of analytic functions. A class
of non-convex integrable parts with two degrees of freedom is considered in
\cite{BounemouraKaloshin14}. In all these works the perturbations are taken in classes of
finitely or infinitely differentiable functions, in which a function can be changed
locally in the phase space; this is not possible in the analytic category.

For analytic systems, diffusion was obtained for a priori chaotic symplectic maps in
\cite{GT17}, and for a priori unstable Hamiltonian systems in
\cite{ChenLlave22,DelshamsZhang25}. To our knowledge, for analytic perturbations of
generic integrable systems the conjecture remained open.

\subsection{The difficulties and the approach}\label{ss:intro-approach}
The proof is outlined in Section~\ref{sec:outline}. Here we indicate how the three
features of the statement shape it.

\emph{Analyticity.} An analytic perturbation cannot be modified near one orbit without
being changed everywhere. Accordingly the perturbation is never localized. In every open
set of directions of the space\/ $\cA_\sigma$ we find a trigonometric polynomial and a
sector around its direction such that all the perturbations of the sector produce,
simultaneously, the prescribed local structures along two finite chains of resonances,
the \emph{routes}, on all the energy levels of an interval \textup{(}Part~V\textup{)}. The degeneracies which may
destroy the mechanism are then removed by a category argument, in which the perturbation
is varied only to the first order, along finitely many analytic directions which
approximate localized ones \textup{(}Parts~I and~VIII\textup{)}.

\emph{All small values of the parameter.} A perturbation $\eps G(\eps)$ moves along a
curve in the space of the perturbations as $\eps$ varies, and a property which holds
outside a set of the first category, or outside a set of measure zero, may fail at some
point of every curve. The remedy is a count of equations. Two disjoint routes are
prepared on one energy level. A degeneracy on one route is described by one more equation
than there are unknowns; a simultaneous degeneracy on both routes is described by two
surplus equations, which compensate for the two parameters: the size of the perturbation
and the energy. By the theorem of Sard, for a generic family the bad energies form a
countable set for every value of the parameter \textup{(}Sections~\ref{sec:reduction}
and~\ref{sec:proof-reduction}\textup{)}, while the energies on which the two routes are
prepared form a set of positive measure \textup{(}Theorem~\ref{thm:verification}\textup{)}.
Thus the energy of the orbit is chosen anew for every $\eps$.

\emph{No convexity.} For a non-convex integrable part a route may have to cross the
\emph{folds} of the map which sends a point of an energy level to the direction of its
frequency vector. At a fold the twist of the return map on the invariant annulus changes
its sign, the variational and the perturbative tools of the twist case fail, and an
invariant circle through the fold would block the route. We show that on a set of
energies of large measure in an interval the level carries, at every fold, an invariant
annulus with a central circle of a special kind, and that, under the exclusion
hypotheses, the orbits pass from one side of the fold to the other
\textup{(}Part~VII\textup{)}. This passage uses two results of a different nature: the
theorem of Birkhoff on the invariant sets of twist maps \cite[Chapter~I]{Herman83}, and
the theorem of Dimitroglou Rizell, Goodman and Ivrii \cite{DGI16} on exact Lagrangian
tori in the cotangent bundle of the two-dimensional torus.

\subsection{What is not proved}\label{ss:intro-not}
The threshold $\eps_0$ depends on the points $p_1$, $p_2$ and on the neighbourhoods, and
it is not estimated. We give no estimate of the time of the passage, we do not prescribe
the energy of the orbit, and we do not construct orbits which visit more than two
neighbourhoods. The families of perturbations are analytic in the parameter on a disc of
a fixed radius. Perturbations which are periodic in time and unbounded domains of actions
are not considered, nor are the other conjectures of \cite[Section~1.8]{Arnold94}.
Genericity is understood in the sense of category in the fixed Banach spaces described
above; nothing is asserted about the measure of the exceptional sets, for instance in
finite-dimensional families of perturbations. These limitations are discussed in
Remarks~\ref{rem:scope} and~\ref{rem:fin-not}.

\subsection{The organization of the paper}\label{ss:intro-org}
Section~\ref{sec:outline} describes the structure of the proof: it contains the definitions
and the statements of the intermediate theorems, many of them in a simplified form, the
ideas of their proofs, a diagram of the dependence of the main statements, a table of the
order in which the objects of the proof are chosen and a list of the principal notation.
Part~I states the results and reduces them to the \emph{exclusion property} of the
integrable part. Part~II studies the unperturbed system: it defines the class\/ $\fH$ and
constructs the routes. Part~III brings the perturbed system to normal forms along a route
and contains the theorems on invariant manifolds. Part~IV studies the model systems of
the nodes. Part~V chooses the perturbation. Part~VI constructs the chains of periodic
orbits along a route and the orbits which shadow them, under a list of exclusion
hypotheses. Part~VII treats the folds. Part~VIII shows that the pairs of a perturbation
and an energy for which both routes have violations lie in the shadows of countably many
exclusion charts. Part~IX assembles the proof.

\section{Outline of the proof}\label{sec:outline}

This section describes the structure of the proof: the definitions and the statements
through which the argument passes, the ideas of the proofs, and the dependence of the main
statements on each other. It is not used in the sequel: all the notions which appear here
are defined again at their places, and nothing is proved here.

The statements are quoted under the numbers which they have in the text. Many of them are
given in a simplified form: we omit the hypotheses and the conclusions which concern the
order in which the constants are chosen, the orders of smoothness and the uniformity of the
estimates. Such statements are marked by the word ``\simp''; the exact statement is the one
which has this number, at its place. A reference in parentheses after a notion or an
assertion indicates the place where the notion is defined or the assertion is proved.

\subsection{The reduction}\label{ss:out-reduction}
This section corresponds to Sections~\ref{sec:setting}--\ref{sec:proof-reduction}.
Let $H_0$ be an integrable part, and let $L=(D_1,D_2)$ be an \emph{admissible pair}: two
balls with rational centres and radii, whose closures are disjoint and lie in $D$, which
meet one component of a regular level of $H_0$ in $D$
\textup{(}Definition~\ref{def:admissible}\textup{)}. The main theorems follow if,
for every such pair and for all the families $G$ of a residual set, the system of
$H_0+\eps G(\eps)$ has, for every small $\eps\ne0$, an orbit on some energy level which
passes from\/ $\T^n\times D_1$ to\/ $\T^n\times D_2$; the passage from the countably many
admissible pairs to arbitrary points and neighbourhoods is elementary
\textup{(}Section~\ref{sec:proof-reduction}\textup{)}.

The perturbation $F=\eps G(\eps)$ and the energy $E$ are treated as independent data. We
call a pair $(F,E)$ \emph{good} if the level $E$ of $H_0+F$ carries the required orbit.
Part~I isolates a property of $H_0$, the \emph{exclusion property}
\textup{(}Definition~\ref{def:exclusion}\textup{)}, which says the following: in every
open set of directions of the space of the perturbations there is a \emph{sector} of
perturbations $F$ and, for every $F$ of the sector, an uncountable set $M_F$ of energies
such that every pair $(F,E)$ with $E\in M_F$ either is good or lies in the \emph{shadow}
of one of countably many \emph{exclusion charts}. An exclusion chart of order $m$ is a
system of $m+2$ real equations $Q(F,x,E)=0$ in $m$ unknowns $x$, depending on $F$ and
$E$, which at its solutions has the maximal rank with respect to the unknowns and to
finitely many directions of variation of $F$, the energy being fixed
\textup{(}Definition~\ref{def:chart}\textup{)}; its shadow is the set of the pairs
$(F,E)$ for which the system has a solution.

\begin{figure}[t]
\centering
\begin{tikzpicture}[scale=0.95,>=Stealth]
\begin{scope}
 \fill[gray!14] (0,0.6) rectangle (5.2,2.8);
 \draw[gray] (0,0.6)--(5.2,0.6) (0,2.8)--(5.2,2.8);
 \draw[->] (0,0)--(5.5,0) node[below] {$r$};
 \draw[->] (0,0)--(0,3.5) node[left] {$E$};
 \node[left] at (0,1.7) {$\cI$};
 \draw[thick] (0.5,0.2) .. controls (1.2,1.5) and (1.7,0.9) .. (2.2,3.2);
 \draw[thick] (2.5,0.2) .. controls (3.0,0.35) and (3.4,0.4) .. (3.4,0.75) -- (3.4,2.65)
   .. controls (3.4,3.0) and (3.9,3.05) .. (4.6,3.2);
 \draw[thick] (4.1,0.2) .. controls (4.5,1.0) and (4.9,1.6) .. (5.2,1.8);
 \draw[dashed] (3.4,0)--(3.4,0.75);
 \node[below] at (3.4,0) {$r_0$};
 \node at (2.6,-0.85) {\small one surplus equation};
\end{scope}
\begin{scope}[xshift=7.4cm]
 \fill[gray!14] (0,0.6) rectangle (5.2,2.8);
 \draw[gray] (0,0.6)--(5.2,0.6) (0,2.8)--(5.2,2.8);
 \draw[->] (0,0)--(5.5,0) node[below] {$r$};
 \draw[->] (0,0)--(0,3.5) node[left] {$E$};
 \node[left] at (0,1.7) {$\cI$};
 \foreach \x/\y in {0.6/1.1,1.0/2.4,1.5/0.9,1.9/1.9,2.3/3.1,2.8/1.3,3.1/2.2,3.6/0.3,3.9/1.7,
   4.3/2.6,4.7/1.0,5.0/2.0}
   \fill (\x,\y) circle (1.5pt);
 \draw[dashed] (3.4,0)--(3.4,3.3);
 \node[below] at (3.4,0) {$r_0$};
 \node at (2.6,-0.85) {\small two surplus equations};
\end{scope}
\end{tikzpicture}
\caption{The plane of the parameter $r=|\eps|$ and of the energy $E$, for one family $G$. In
black: the pairs $(r,E)$ for which $(rG(r),E)$ lies in the shadow of a chart. With one
surplus equation the substituted system has one equation less than unknowns, its solutions
form curves, and a transversality argument of the first order does not exclude a vertical
segment: all the energies of an interval\/ $\cI$ of admissible energies may be lost for some
$r_0$. With two surplus equations
the system is square, for a generic family its solutions are isolated, and countably many
energies are lost for all $r$ together.}\label{fig:o-count}
\end{figure}
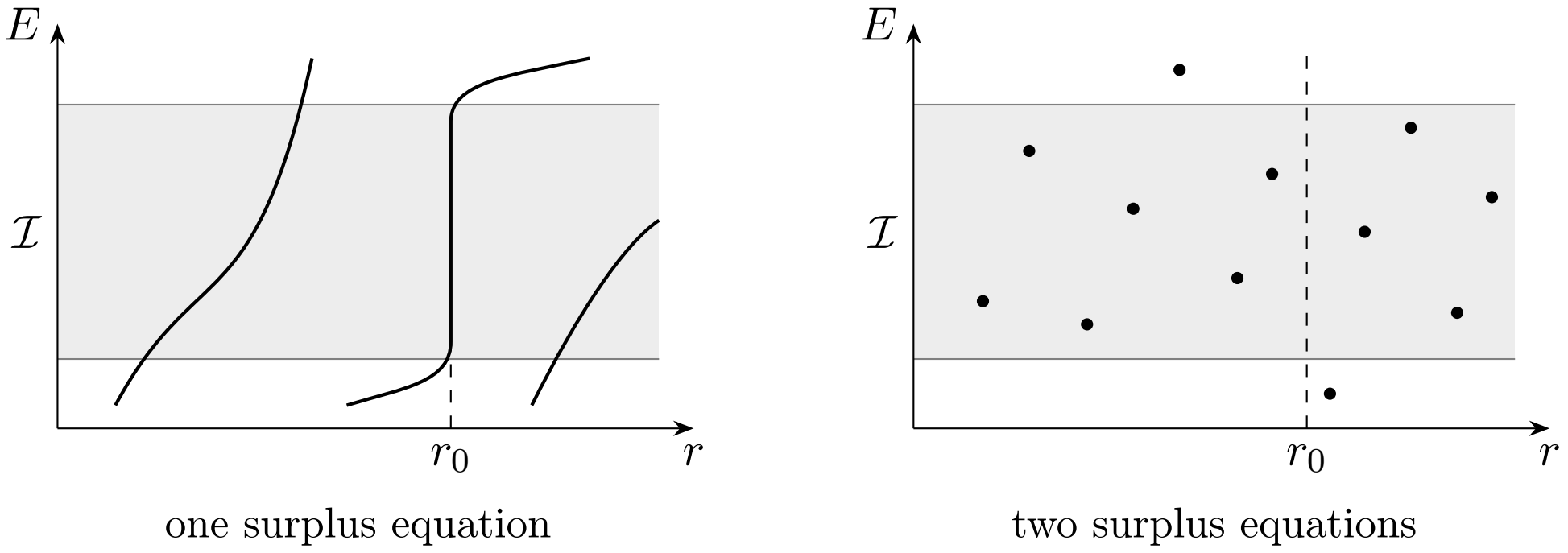

The reduction theorem \textup{(}Theorem~\ref{thm:reduction}\textup{)} derives the main
theorems from the exclusion property. Its idea is the following. Substitute
$F=rG(r)$, $r=\eps>0$ \textup{(}negative $\eps$ are reduced to positive ones by an involution
of the families\textup{)}, into the equations of a chart: one obtains $m+2$ equations in the
$m+2$ unknowns $(x,r,E)$. For a generic family $G$ this square system has only
nondegenerate solutions, by a version of the theorem of Sard
\textup{(}Appendix~\ref{app:sard}\textup{)}, so its solutions are isolated and the set of
the pairs $(r,E)$ which lie in the shadows of the charts is countable. Hence for every
small $r$ all the energies of the uncountable set $M_{rG(r)}$, with countably many
exceptions, are good. The genericity is obtained separately in every slice of families
with a prescribed dependence on the parameter. Two surplus equations are essential: with
one surplus equation the bad set of pairs $(r,E)$ would only be small, and it could
contain all the admissible energies for some values of $r$
\textup{(}Figure~\ref{fig:o-count}, Section~\ref{ss:three}\textup{)}. That a property which
holds on every ray $\{aw:a>0\}$ need not hold along the curve $r\mapsto rG(r)$ is the reason
for which the exclusion property is formulated on sectors
\textup{(}Remark~\ref{rem:rays}\textup{)}.

The rest of the paper proves the exclusion property for the integrable parts of an open
dense class\/ $\fH$ \textup{(}Theorem~\ref{thm:verification}\textup{)}. It is obtained
from three conditions \textup{(}Section~\ref{ss:three}\textup{)}: \ref{C1} on the levels
$E\in M_F$ two \emph{routes} from $D_1$ to $D_2$ are prepared, over disjoint sets of
actions; \ref{C2} if one of the two routes has no \emph{violations}, the level carries
the required orbit; \ref{C3} if both routes have violations, the pair $(F,E)$ lies in the
shadow of an exclusion chart. A violation on one route is described by $m_i+1$ equations
in $m_i$ unknowns. Since the two routes are disjoint, the rank of these equations can be
computed with variations of the perturbation which are supported near one route and do
not affect the equations of the other; such variations are not analytic, and they are
approximated by analytic directions \textup{(}Section~\ref{sec:o-charts}\textup{)}. Thus
a simultaneous violation on both routes gives $m_1+m_2+2$ independent equations in
$m_1+m_2$ unknowns. This is the reason for preparing two routes.

\osection{The geometry of the integrable part}\label{sec:o-geometry}

This section corresponds to Part~II\ofF; the perturbation does not appear in it.
We write $H=H_0\in\Xz$,
\[
 g=\nabla H,\qquad m=n-1,\qquad l=n-2,\qquad\Lambda_E=\{p\in D:\ H(p)=E\}.
\]

\osubsection{The frequency map on a level}\label{ss:o-frequency}
The vector $g(p)$ is the frequency vector of the unperturbed torus over $p$, and its
direction $\gamma(p)=[g(p)]\in\PP^{n-1}$ is the \emph{frequency direction}. Let
$T_p=g(p)^\perp$ be the tangent space of the level through $p$, and let\/ $\cQ_p$ be the
restriction of the Hessian $H''(p)$ to $T_p$.

All the computations are made in \emph{clock charts}. An integer clock chart near a point is
a matrix $M\in GL(n,\Z)$ with rows $k_1,\dots,k_n$ such that $\nu=k_n\cdot g>0$ there. It
defines the angles $(x,t)=M\theta\in\T^m\times\T$, of which the last one, $t=k_n\cdot\theta$,
is the \emph{clock}, and the conjugate actions $(z,P)$, $p=\sum_{i\le m}z_ik_i+Pk_n$. The
\emph{level function} $h(z,E)$ is defined by
\begin{equation}\label{eq:o-level}
 H\Bigl(\sum_{i\le m}z_ik_i-h(z,E)\,k_n\Bigr)=E ,
\end{equation}
so that $z$ is a coordinate system on every level. Then \FT{Lemma}{lem:level}
\[
 h_z=\omega,\qquad\omega_i=\frac{k_i\cdot g}{\nu},\qquad\qquad
 h_{zz}=\frac1\nu\,\cQ_p\ \text{ in the basis of $T_p$ which corresponds to $\partial_{z_i}$.}
\]
The numbers $\omega_i$ are the frequencies of the angles $x_i$ counted in turns of the clock;
they are affine coordinates on\/ $\PP^{n-1}$. Thus in the coordinates $z$ and $\omega$
\emph{the map $\gamma|_{\Lambda_E}$ is the gradient map $z\mapsto h_z(z,E)$, and its
derivative is the symmetric matrix $h_{zz}$}.

\begin{ostat}{definition}{def:o-fold}{}{}
A point $p\in D$ with $g(p)\ne0$ is \emph{regular} if\/ $\cQ_p$ is nondegenerate. It is a
\emph{fold point} if\/ $\ker\cQ_p$ is spanned by one vector $k$, and
\[
 H''(p)\,k\ne0,\qquad D^3H(p)[k,k,k]\ne0 .
\]
\end{ostat}

Near a regular point $\gamma|_{\Lambda_E}$ is a local diffeomorphism. At a fold point it has
a fold singularity; the fold points form an analytic hypersurface\/ $\cF$ in $D$, transversal
to the levels, and the condition $H''k\ne0$ means that the image of the fold moves with the
energy \FT{Lemma}{lem:fold}. If $H$ is strictly convex, all the points are regular.

\osubsection{Edges, weak frequency and twist}\label{ss:o-edges}
A two-dimensional subspace\/ $\Pi\subset\R^n$ is \emph{rational} if it is spanned by integer
vectors; its \emph{resonance module} $\Gamma_\Pi=\Pi^\perp\cap\Z^n$ is a lattice of rank $l$.
The \emph{edge set} of\/ $\Pi$ on the level $E$ is\/
$\{p\in\Lambda_E:\ g(p)\in\Pi\setminus\{0\}\}$: the set of the points of the level whose tori
satisfy the $l$ independent resonance relations $k\cdot g(p)=0$, $k\in\Gamma_\Pi$. The plane
is \emph{nondegenerate at $p$} if the restriction of\/ $\cQ_p$ to\/ $\Pi^\perp$ is
nondegenerate. A clock chart is \emph{adapted to\/ $\Pi$} if its first $l$ rows form a basis
of\/ $\Gamma_\Pi$; then we write $z=(I,J)\in\R^l\times\R$ and call $I$ the \emph{strong
actions} and $J$ the \emph{weak action}. In an adapted chart the edge set is given by
$h_I=0$ and nondegeneracy means $\det h_{II}\ne0$.

\begin{ostat}{lemma}{lem:o-edge}{}{}
Let\/ $\Pi$ be nondegenerate at $p_0\in\Lambda_{E_0}$. In an adapted clock chart the edge set
near $p_0$ is an analytic curve $I=I_*(J,E)$ on every nearby level. Its \emph{weak
frequency} and its \emph{twist} are
\[
 \Omega(J,E)=h_J\bigl(I_*(J,E),J,E\bigr),\qquad
 \partial_J\Omega=\frac{\det h_{zz}}{\det h_{II}} .
\]
The twist vanishes exactly at the points of the edge which are not regular. If $p_0$ is a
fold point, then $\partial_J\Omega=0$ and $\partial_J^2\Omega\ne0$ at $p_0$; on every nearby
level the edge has one fold point, at $J=J_f(E)$, the twist has opposite signs on its two
sides, and the \emph{fold frequency} $\omega_f(E)=\Omega(J_f(E),E)$ satisfies
$\omega_f'(E)\ne0$.
\end{ostat}

Along an edge the $l$ \emph{strong} angles $k_i\cdot\theta$, $i\le l$, do not move, and the
\emph{weak} angle makes\/ $\Omega$ turns during one turn of the clock. The points of an edge
at which\/ $\Omega$ is rational are those whose tori are foliated by periodic orbits; at
such points edges of different planes meet. For a primitive $k\in\Z^n$ the \emph{wall}
$W_k=\{p:\ g(p)\ne0,\ k\cdot g(p)=0\}$ is the set of the points at which $k$ is resonant.

\osubsection{The class of integrable parts}\label{ss:o-class}
Let $j^r_pH$ be the $r$-jet of $H$ at $p$. Let\/ $\Sigma$ be the closed semialgebraic set of
the $3$-jets which are neither regular nor fold jets, with a fixed Whitney stratification by
semialgebraic manifolds; its strata with $g\ne0$ have codimension at least two.

\begin{ostat}{definition}{def:o-class}{}{}
The class\/ $\fH$ is the set of all $H\in\Xz$ such that:
\begin{enumerate}[label=\textup{(H\arabic*)},leftmargin=*]
\item\label{oH1} all the critical points of $H$ in\/ $\overline D$ are nondegenerate, with
pairwise different critical values;
\item\label{oH2} there are no $p\in\overline D$ and no unit vector $x$ with
$D^jH(p)[x,\dots,x]=0$ for all $2\le j\le2n+1$;
\item\label{oH3} the map $p\mapsto j^3_pH$ is transversal to the strata of\/ $\Sigma$ at
every point of\/ $\overline D$;
\item\label{oH4} $j^{r_0}_pH\notin\Smix$ for every $p\in\overline D$, where $r_0=n^2+3n$ and\/
$\Smix$ is a closed semialgebraic set of codimension at least $n+1$ in the space of the
$r_0$-jets, defined in \FTn{Section}{ss:mixing}.
\end{enumerate}
\end{ostat}

The set\/ $\Smix$ is described as follows. In a real clock chart whose first row is $k$,
near a regular point of the wall $W_k$ with\/ $\cQ_p(k,k)\ne0$, write $\omega=(\xi,y)$, so
that the wall is\/ $\{\xi=0\}$, and
\[
 h_{zz}=\begin{pmatrix}A&A\chi^t\\ A\chi&S+A\chi\chi^t\end{pmatrix} ;
\]
the vector $\chi\in\R^l$, a function of the point, is the \emph{mixing vector}: it measures
how the resonance $k$ is coupled, through the Hessian, with the remaining frequencies. A
jet belongs to\/ $\Smix$ if, in some linear clock chart and for some nonzero $v,w\in\R^l$,
the function $t\mapsto v\cdot\chi(0,y_0+tw)$ on the wall has vanishing derivatives of all
the orders from $2$ to $r_0-2$ at $t=0$. Condition \ref{oH4} is imposed in \emph{all} real
linear coordinate systems at once. This is essential: the integer charts in which it is used
are not known in advance and are unbounded, and a countable intersection of open dense
conditions would not give an open set.

\begin{ostat}{theorem}{thm:o-class}{}{}
The class\/ $\fH$ is open and dense in\/ $\Xz$. For $H\in\fH$:
\begin{enumerate}[label=\textup{(\alph*)},leftmargin=*]
\item $H$ is Morse with distinct critical values on $D$, and no function $t\mapsto H(p+tx)$
is affine on an interval;
\item the points with $g\ne0$ which are neither regular nor fold points form a finite union
of submanifolds of codimension at least two, and the fold points form an analytic
hypersurface\/ $\cF$ or the empty set;
\item no mixing function $t\mapsto v\cdot\chi(0,y_0+tw)$ is affine near $t=0$, and\/
$\cQ_p(k,k)$ does not vanish identically on an open subset of the regular part of a wall
$W_k\cap\Lambda_E$.
\end{enumerate}
\end{ostat}

Openness holds because the conditions are imposed on jets of a bounded order over the
compact set\/ $\overline D$; density is proved by transversality arguments with
perturbations by polynomials; for \ref{oH2} and \ref{oH4} the excluded sets of jets have a
codimension greater than $n$ \FT{Section}{ss:class-proof}.

\osubsection{The reference energy}\label{ss:o-reference}
Let $H\in\fH$ and $L=(D_1,D_2)\in\cL(H)$. The routes are constructed on one level $E_*$,
which is fixed before the perturbation is considered, and are then continued to the nearby
levels. A \emph{reference energy} \FT{Definition}{def:reference} is a regular value $E_*$ of
$H$, of its restrictions to the strata of the bad set and to the manifolds\/
$\cF\cap W_k$, such that for every edge through a fold point of\/ $\Lambda_{E_*}$ the fold
frequency satisfies, for some $q$,
\begin{equation}\label{eq:o-dioph}
 \begin{gathered}
 \omega_f(E_*)\in\cD_q=\Bigl\{\omega:\ \dist(j\omega,\Z)\ge\frac1{q\,j^2}\
 \text{for all }j\ge1\Bigr\},\\
 E_*\ \text{is a density point of the set }\{E:\ \omega_f(E)\in\cD_q\}.
 \end{gathered}
\end{equation}
Almost every energy of an interval is a reference energy
\FT{Proposition}{prop:reference}; here $\omega_f'\ne0$ is used. Condition
\eqref{eq:o-dioph} is the origin of the sets $M_F$ of the exclusion property: for finitely
many folds, the energies near $E_*$ at which all the fold frequencies are Diophantine with
one constant have density one at $E_*$.

\osubsection{Routes}\label{ss:o-routes}
Let\/ $\cK\subset\Z^n$ be a finite set of primitive vectors, the \emph{old rows}; in the
proof these are the directions of the harmonics of the trigonometric polynomial $V_0$ which
approximates the given direction of the perturbation \textup{(}Section~\ref{sec:o-prep}%
\textup{)}. Their walls are the \emph{old walls}. An \emph{edge segment} is a pair
$(\Pi,\seg)$ of a rational plane and of a compact arc $\seg$ of its edge set on\/
$\Lambda_{E_*}$ such that\/ $\Pi$ is nondegenerate at all the points of $\seg$ and every
point of $\seg$ is regular or a fold point.

\begin{ostat}{definition}{def:o-route}{}{}
A \emph{route} in an open set $U\subset D$ is a finite sequence of edge segments
$(\Pi_i,\seg_i)$, $1\le i\le r$, in $U$ such that:
\begin{enumerate}[label=\textup{(R\arabic*)},leftmargin=*]
\item $\seg_i$ joins $x_{i-1}$ to $x_i$, where $x_0\in D_1$ and $x_r\in D_2$, and the union
of the arcs is a simple arc;
\item $\Pi_i\ne\Pi_{i+1}$, and the points $x_i$, $0<i<r$, are regular and lie on no old wall
\textup{(}the \emph{free turns}\textup{)};
\item every $\seg_i$ contains finitely many fold points, in its interior;
\item every $\seg_i$ meets the old walls in finitely many interior points, each of which is
regular, lies on exactly one old wall $W_k$, and satisfies\/ $\cQ_x(k,k)\ne0$,
$k\notin\Gamma_{\Pi_i}$ \textup{(}the \emph{old-wall nodes}\textup{)}.
\end{enumerate}
The \emph{nodes} of the route are its free turns and its old-wall nodes.
\end{ostat}

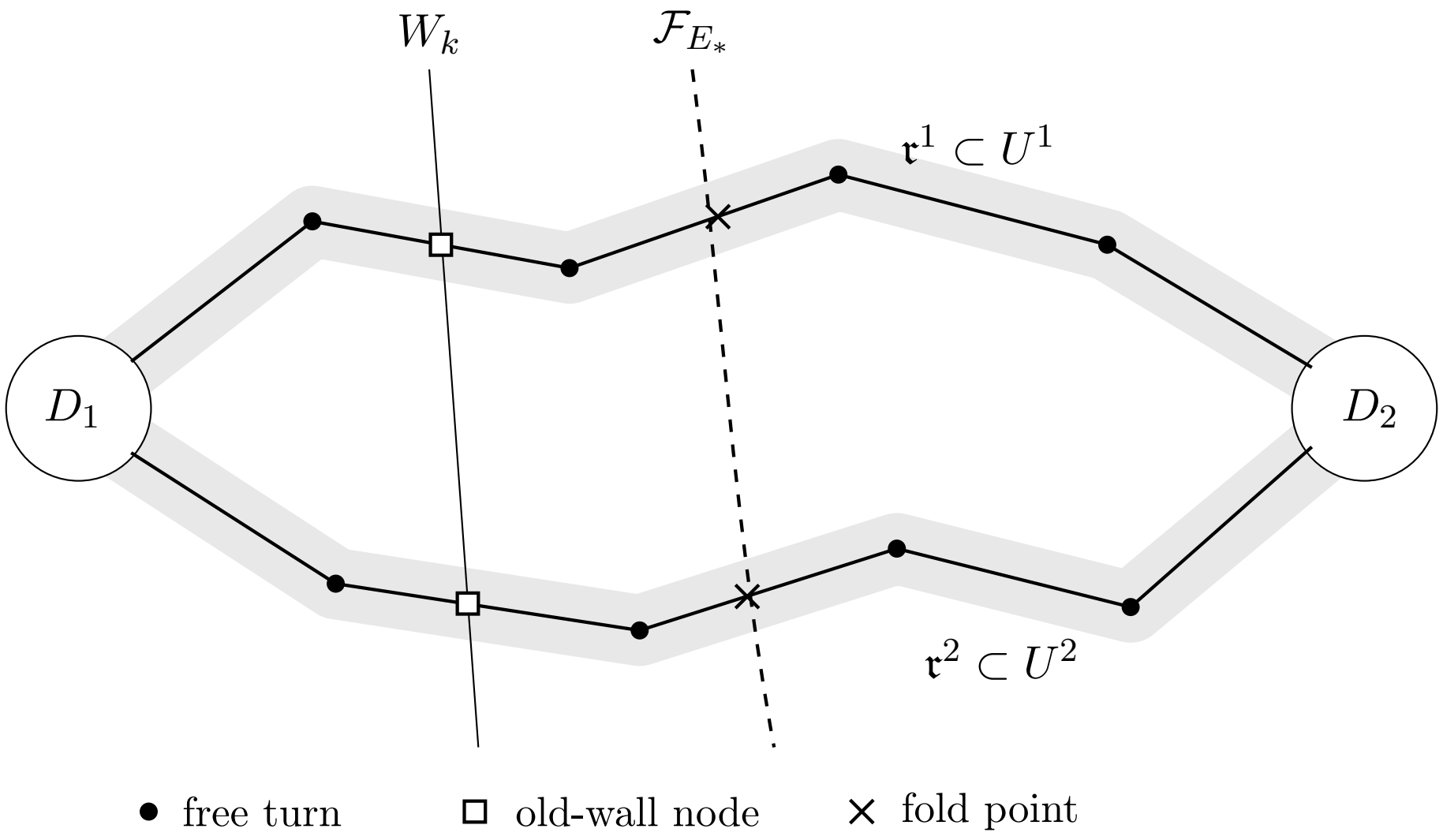
\begin{figure}[t]
\centering
\begin{tikzpicture}[>=Stealth,scale=0.98]
 \draw[line width=17pt,gray!18,line cap=round,line join=round]
   (0.2,0.2)--(2,1.6)--(4.2,1.2)--(6.5,2.0)--(8.8,1.4)--(10.8,0.2);
 \draw[line width=17pt,gray!18,line cap=round,line join=round]
   (0.2,-0.2)--(2.2,-1.5)--(4.8,-1.9)--(7,-1.2)--(9,-1.7)--(10.8,-0.2);
 \draw[fill=white] (0,0) circle (0.62);
 \draw[fill=white] (11,0) circle (0.62);
 \node at (-0.05,0) {$D_1$};
 \node at (11.05,0) {$D_2$};
 \draw[dashed,thick] (5.25,2.9) .. controls (5.5,1.0) and (5.6,-1.0) .. (5.95,-2.9);
 \node[above] at (5.25,2.9) {$\cF_{E_*}$};
 \draw[thin] (3.0,2.9)--(3.42,-2.9);
 \node[above] at (3.0,2.9) {$W_k$};
 \draw[thick] (0.45,0.4)--(2,1.6)--(4.2,1.2)--(6.5,2.0)--(8.8,1.4)--(10.55,0.35);
 \draw[thick] (0.45,-0.38)--(2.2,-1.5)--(4.8,-1.9)--(7,-1.2)--(9,-1.7)--(10.55,-0.33);
 \foreach \p in {(2,1.6),(4.2,1.2),(6.5,2.0),(8.8,1.4),(2.2,-1.5),(4.8,-1.9),(7,-1.2),(9,-1.7)}
   \fill \p circle (2.2pt);
 \foreach \p in {(3.1,1.4),(3.33,-1.67)}
   \draw[fill=white,thick] \p ++(-0.09,-0.09) rectangle ++(0.18,0.18);
 \foreach \p in {(5.47,1.64),(5.72,-1.61)}
   {\draw[thick] \p ++(-0.1,-0.1) -- ++(0.2,0.2); \draw[thick] \p ++(-0.1,0.1) -- ++(0.2,-0.2);}
 \node at (7.7,2.25) {$\mathfrak r^1\subset U^1$};
 \node at (7.9,-2.15) {$\mathfrak r^2\subset U^2$};
 \fill (0.6,-3.45) circle (2.2pt); \node[right] at (0.75,-3.45) {\small free turn};
 \draw[fill=white,thick] (3.3,-3.54) rectangle ++(0.18,0.18);
   \node[right] at (3.6,-3.45) {\small old-wall node};
 \draw[thick] (6.6,-3.55) -- ++(0.2,0.2); \draw[thick] (6.6,-3.35) -- ++(0.2,-0.2);
   \node[right] at (6.9,-3.45) {\small fold point};
\end{tikzpicture}
\caption{Two routes on the reference level $\Lambda_{E_*}$, drawn schematically. Away from the
fold hypersurface the frequencies are local coordinates on the level, in which the edges are
segments of rational lines; on the fold hypersurface they are not, and there the picture shows
the level itself. The routes lie in two sets
$U^1$, $U^2$ with disjoint closures. Each of them crosses the fold hypersurface\/
$\cF_{E_*}$ and the old walls transversally, in the interior of its
segments.}\label{fig:o-routes}
\end{figure}

Two routes are shown schematically in Figure~\ref{fig:o-routes}.

At a node all the frequency ratios are rational: the resonance module has the rank $m$. At a
free turn it contains $\Gamma_{\Pi_i}+\Gamma_{\Pi_{i+1}}$, with the common part
$\Gamma_0=\Gamma_{\Pi_i}\cap\Gamma_{\Pi_{i+1}}$ of rank $n-3$ and two \emph{active rows}
$\kappa,\kappa'$; at an old-wall node on $W_k$ it contains\/ $\Z k\oplus\Gamma_{\Pi_i}$. The
models of the nodes \textup{(}Section~\ref{ss:o-models}\textup{)} require that the two rows
which meet at a node be weakly coupled. For two rows $\kappa_1,\kappa_2$ let
$\kappa_i^\perp$ be their components\/ $\cQ_x$-orthogonal to\/ $\Gamma_0\otimes\R$, and
\[
 A=\cQ_x(\kappa_1^\perp,\kappa_1^\perp),\qquad C=\cQ_x(\kappa_2^\perp,\kappa_2^\perp),\qquad
 b=\cQ_x(\kappa_1^\perp,\kappa_2^\perp)/A .
\]
The \emph{node condition} \FT{Definition}{def:node-condition} is
\begin{equation}\label{eq:o-node}
 A\ne0,\qquad0<|b|<\tfrac18,\qquad C\,(C-Ab^2)>0 ;
\end{equation}
the row $\kappa_1$ is then called \emph{senior} and $\kappa_2$ \emph{junior}.

\begin{ostat}{theorem}{thm:o-routes}{two routes}{\simp}
Let $H\in\fH$, $L\in\cL(H)$, let $E_*$ be a reference energy and\/ $\cK$ a finite set of old
rows. There are open sets $U^1,U^2\subset D$ with disjoint compact closures and, in each of
them, finitely many open sets around points of the old walls \textup{(}the
\emph{pads}\textup{)}, depending only on these data, with the following property. For every
choice of tolerances for the pads there are a route\/ $\mathfrak r^1$ in $U^1$ and a route\/
$\mathfrak r^2$ in $U^2$ such that:
\begin{enumerate}[label=\textup{(\alph*)},leftmargin=*]
\item every old-wall node lies in a pad, and there the coupling coefficients of a basis of\/
$\Gamma_\Pi$ with the old row, and the Hessian on\/ $\Gamma_\Pi$ after the elimination of the
old row, normalized by a large factor, lie in the prescribed windows;
\item every free turn satisfies the node condition \eqref{eq:o-node};
\item at every fold point $p$ of a segment $(\Pi,\seg)$ the fold frequency satisfies
\eqref{eq:o-dioph}, and the only integer vectors which are resonant at $p$ are those of\/
$\Gamma_\Pi$;
\item for $n=3$ the rows of the old walls and of the segments carry a total order, the
\emph{seniority}, compatible with \eqref{eq:o-node} at all the nodes; and, apart from the
free turns, a row of one segment is resonant on the other segments only at finitely many
regular points, which are neither nodes nor fold points.
\end{enumerate}
\end{ostat}

The order of the quantifiers matters: the sets $U^\varrho$ and the pads are fixed first; the
tolerances are dictated later by the models of the nodes; the integer rows of the routes are
chosen last and are not bounded in terms of the preceding data. The routes are continued
analytically to the levels $E$ near $E_*$ \FT{Proposition}{prop:continuation}.

\emph{On the proof} \FTs{Sections~\fnum{ss:routes-arcs}--\fnum{ss:routes-three}}. Two arcs from
$D_1$ to $D_2$ are put in general position with respect to the fold hypersurface, the old
walls and the sets of codimension two; this fixes $U^\varrho$ and the pads. Near a regular
point the frequencies $\omega$ are coordinates on the level, and a segment with rational end
points in these coordinates is an arc of an edge. A fold is crossed along a rational line
which is transversal to the image of the fold. At an old wall the integer rows are found by
an arithmetic argument, and it is here that \ref{oH4} is used: it allows one to choose a
point of the wall at which the derivative of the mixing vector satisfies countably many
conditions of irrationality; then the coupling coefficients of the new rows with the old
row, computed at suitable rational points of the wall, are equidistributed modulo one and
can be placed in a prescribed window. The pieces are joined by broken lines with rational vertices whose
consecutive directions are almost orthogonal with respect to the form $h_{zz}^{-1}$, which
gives \eqref{eq:o-node}; for $n=3$ the signs and the seniority require a separate argument.

\osection{Normal forms and the choice of the perturbation}\label{sec:o-prep}

This section corresponds to Parts~III, IV and~V\ofF. Part~III writes the system
of $H+F$ near the places of a route as a small perturbation of model systems; Part~IV studies
the models of the nodes; Part~V shows that the required normal forms hold for all the
perturbations of a sector, which can be found in every open set of directions. Together with
Section~\ref{sec:o-geometry} this is the part of condition \oC{1} which does not concern
the folds.

\osubsection{The reduced system}\label{ss:o-reduced}
Let $M$ be an integer clock chart with the angles $(x,t)$ and the actions $(z,P)$
\textup{(}Section~\ref{ss:o-frequency}\textup{)}. For a small perturbation $F$ the level
function $h_F(x,t,z,E)$ of $H+F$ is defined by the equation $H+F=E$ solved with respect to
the action of the clock, $P=-h_F$, and
\[
 h_F=h+\frac{F}{\nu}\Big|_{P=-h(z,E)}+O\bigl(\|F\|^2\bigr).
\]
On the level $E$ the clock $t$ increases along the solutions, and with $t$ as the time they
satisfy
\begin{equation}\label{eq:o-reduced}
 \frac{dx}{dt}=\partial_zh_F,\qquad\frac{dz}{dt}=-\partial_xh_F,\qquad
 p\cdot d\theta\big|_{\{H+F=E\}}=z\cdot dx-h_F\,dt
\end{equation}
\FT{Lemma}{lem:reduction}. This is a Hamiltonian system with $m=n-1$ degrees of freedom which
is periodic in the time; one turn of the clock is one return to the section\/ $\{t=0\}$ of
the level. All the normal forms are obtained from \eqref{eq:o-reduced} by explicit exact
changes of variables, and for each of them the relation between the action forms is recorded:
it is needed later, when the actions of periodic orbits found in different charts are
compared.

\osubsection{Edges: the strong system and the weak pair}\label{ss:o-edge-form}
Let $p_b$ be a point of an edge of a route on the level $E$, in a clock chart adapted to its
plane\/ $\Pi$, with the strong angles $\psi\in\T^l$, the weak angle $y$, and the weak
frequency\/ $\Omega_b$ and the twist\/ $\Omega_b'$ of the edge at $p_b$
\textup{(}\oref{lem:o-edge}\textup{)}. The perturbation is taken in the form
\begin{equation}\label{eq:o-F}
 F=\lambda\,\bigl(V_0+\vartheta\,V_1+\vartheta\,R\bigr),\qquad d=\sqrt{\lambda\vartheta},
\end{equation}
where $V_0$, $V_1$ are trigonometric polynomials, $0<\vartheta\le1$ is their relative
strength, and $R$ is small in a norm $C^k$ on the real domain. After the rescaling of the
actions by the \emph{unit} $d$ around $p_b$, the passage to the time $s=d\,t$, and an exact
shift of the momenta which removes the harmonics that are not resonant at $p_b$, the reduced
Hamiltonian becomes \FT{Proposition}{prop:edge-field}
\begin{equation}\label{eq:o-edge}
 K=\frac{\Omega_b}{d}\,j+\tfrac12\,\Omega_b'\,j^2\;+\;\tfrac12\,P\cdot\mathsf KP+V_s(\psi)\;+\;G,
\end{equation}
where $(Y,j)$ is the weak pair, $(\psi,P)$ are the strong pairs,
$\mathsf K=h_{II}(p_b)$, and
\[
 V_s(\psi)=\frac1{\nu(p_b)}\sum_{k\in\Gamma_\Pi\setminus\{0\}}
 \Bigl(\frac{\widehat V_0(k,p_b)}{\vartheta}+\widehat V_1(k,p_b)\Bigr)e^{2\pi ik\cdot\theta}
\]
is the \emph{strong potential}, formed by the harmonics of the perturbation which are resonant
along the whole edge; for $k\in\Gamma_\Pi$ the phase $k\cdot\theta$ is an integer combination
of the strong angles. The error satisfies
$\|G\|\le C\,(\xi+d\,\sigma_b+d/\vartheta+\lambda/\vartheta)$, where $\xi$ bounds $R$ and
$\sigma_b$ is the largest inverse divisor of the harmonics removed, those of $V_0$ being
counted with the weight $1/\vartheta$. The pair
$(\mathsf K,V_s)$ is the \emph{strong system}: a mechanical system on\/ $\T^l$, with a kinetic
part which may be indefinite. The weak pair carries a rotation which is fast in the time $s$
and the twist\/ $\Omega_b'$.

Suppose that the strong system has a \emph{saddle}: a critical point $\psi_*$ of $V_s$ at
which the linearized system is hyperbolic. Then the strong pairs are eliminated:

\begin{ostat}{theorem}{thm:o-hyp}{elimination of hyperbolic pairs}{\simp}
If the error $G$ in \eqref{eq:o-edge} is below a threshold which depends on the strong system
and on a bound for\/ $|\Omega_b'|$, but \emph{not} on $\Omega_b$ and $d$, then all the
solutions which stay near the saddle of the strong system lie on an invariant graph
$(\psi-\psi_*,P)=\mathsf Z(s,Y,j)$, which has strong stable and unstable fibres, and in
suitable coordinates on the graph the restricted system is Hamiltonian with
\[
 \widehat K=\frac{\Omega_b}{d}\,\hat\jmath+\tfrac12\,\Omega_b'\,\hat\jmath^{\,2}
 +G\big|_{\psi=\psi_*,P=0}+O\bigl(\|G\|^2\bigr).
\]
\end{ostat}

Thus over a piece of an edge the level contains a normally hyperbolic invariant manifold of
dimension three, and the map of one turn of the clock on it, the map of the time $d$ of the
system of\/ $\widehat K$, is an exact map of an annulus which is close to the integrable twist
map $(\hat Y,\hat\jmath)\mapsto(\hat Y+\Omega_b+d\,\Omega_b'\hat\jmath,\ \hat\jmath)$. Theorems
of this type go back to Fenichel and to Hirsch, Pugh and Shub \cite{Fenichel71,HPS77}.
\OvFull{In \cite{Full}}{Here} they are proved in the form which is needed \FT{Section}{sec:nhim}: with
constants which do not depend on the velocity\/ $\Omega_b/d$ of the free rotation and on the
period of the time dependence, and with the Hamiltonian of the restricted system computed up
to the second order in the error.

\osubsection{Nodes and their models}\label{ss:o-models}
At a node $p_*$ all the $m$ angles of a suitable clock chart are slow. In the unit
$\delta=\sqrt\lambda$ and the time $s=\delta t$ the reduced Hamiltonian of $H+\lambda B$ on
the level $E$ is \FT{Theorem}{thm:fullnode}
\begin{equation}\label{eq:o-node-form}
 \begin{gathered}
 K=\tfrac12\,J\cdot Q_*J+\bar V_*(x)+O\bigl(\sqrt\lambda+|E-E_*|+\|B-B_*\|\bigr),\\
 \bar V_*(x)=\frac1{\nu(p_*)}\sum_{k\in\Gamma_{p_*}}\widehat B_*(k,p_*)\,e^{2\pi ik\cdot\theta},
 \end{gathered}
\end{equation}
where $Q_*=h_{zz}(p_*)$ and $B_*$ is a reference perturbation: the model is a mechanical
system on\/ $\T^m$ whose potential consists of the harmonics which are resonant at the node,
with their coefficients \emph{at the point} $p_*$. The actions are counted from the
continuation of the node to the level $E$.

Two models occur. For $n=3$, and at the free turns for $n\ge4$ after the elimination of the
$n-3$ pairs which are common to the two edges, it is the \emph{model of two active angles}
\begin{equation}\label{eq:o-active}
 \mathsf H=\tfrac A2\,(I+bJ)^2+\tfrac D2\,J^2+V(x)+\eta\,\sign(D)\cos(2\pi z)+\Psi(x,z)
\end{equation}
on $T^*\T^2$, where $A>0$, $D\ne0$, $0<|b|<\frac18$, $D+Ab^2$ has the sign of $D$
\textup{(}this is the node condition \eqref{eq:o-node}\textup{)}, the potential $V\le0$ of the
\emph{senior} pair $(x,I)$ has a nondegenerate maximum $V(0)=0$, the number $\eta>0$ is the
small \emph{strength} of the \emph{junior} pair $(z,J)$, and\/ $\Psi$ is a small
\emph{correction}. At an old-wall node for $n\ge4$ the model has one senior pair and $l$
junior pairs:
\begin{equation}\label{eq:o-wall}
 \begin{gathered}
 \mathsf H=\tfrac A2\,(I+b\cdot J)^2+\tfrac12\,J\cdot DJ+V(x)+\eta\,Z(z)+\Psi(x,z),\\
 Z(z)=\kappa^2\cos(2\pi z_1)+\sum_{i\ge2}\cos(2\pi z_i),
 \end{gathered}
\end{equation}
where $D=d\,G$ with $G$ close to a diagonal matrix of signs, $A/d$ and $b_2,\dots,b_l$ are
small, and $b_1$ lies in a fixed interval; the admissible deviations are \emph{tolerances},
which are fixed before the integer rows of the route are chosen
\textup{(}\oref{thm:o-routes}(a)\textup{)}. For $\eta=0$, $\Psi=0$ the senior pair is a
pendulum; its rotations with the energy $e>0$ correspond to the edge of the junior rows on
the two sides of the node, and the limit $e\to0$ is the \emph{old saddle}.

\begin{ostat}{theorem}{thm:o-models}{the models of the nodes}{\simp}
For the model \eqref{eq:o-active}, and for the model \eqref{eq:o-wall} whose data lie within
the tolerances, the following holds for every sufficiently small strength $\eta$, then for
every sufficiently far cut $e_{\mathrm{cut}}$, and then for almost every sufficiently small
correction\/ $\Psi$ with the spectrum in a suitable finite set. For each direction
$\sigma=\pm1$ of the rotation of the senior angle:
\begin{enumerate}[label=\textup{(\roman*)},leftmargin=*]
\item \emph{Rotations.} There is an analytic family of periodic orbits $\gamma^\sigma(\cE)$,
one on each level\/ $\cE\in[\cE_P,\cE_{\mathrm{cut}}]$, on which the senior angle makes one
turn in the direction $\sigma$ and the junior angles return. Each of them is hyperbolic in its
level, has a homoclinic orbit which is transverse in the level, and the period of the family
has a nonzero derivative with respect to the level \textup{(}a \emph{twist}\textup{)}. If
$D<0$, respectively if all the signs of $G$ are negative, there are instead two such
families, on the levels\/ $[\cE_t,\cE_P]$ and\/ $[\cE_t,\cE_{\mathrm{cut}}]$, which are joined
on two levels by transverse connections, one in each direction.
\item \emph{The old saddle.} On the level\/ $\cE_P$ there is a hyperbolic periodic orbit
$C_s^\sigma$ near the old saddle, on which the first junior angle makes one turn; it belongs
to a family with a twist and is joined with the orbit $P^\sigma=\gamma^\sigma(\cE_P)$ by
transverse connections in both directions.
\item \emph{The far end.} The orbit $\gamma^\sigma(\cE_{\mathrm{cut}})$ is close, with an
error of order $e_{\mathrm{cut}}^{-1/2}$, to the rotation of the pendulum with the energy
$e_{\mathrm{cut}}$ and with the junior angles at a definite equilibrium of their potential.
\end{enumerate}
\end{ostat}

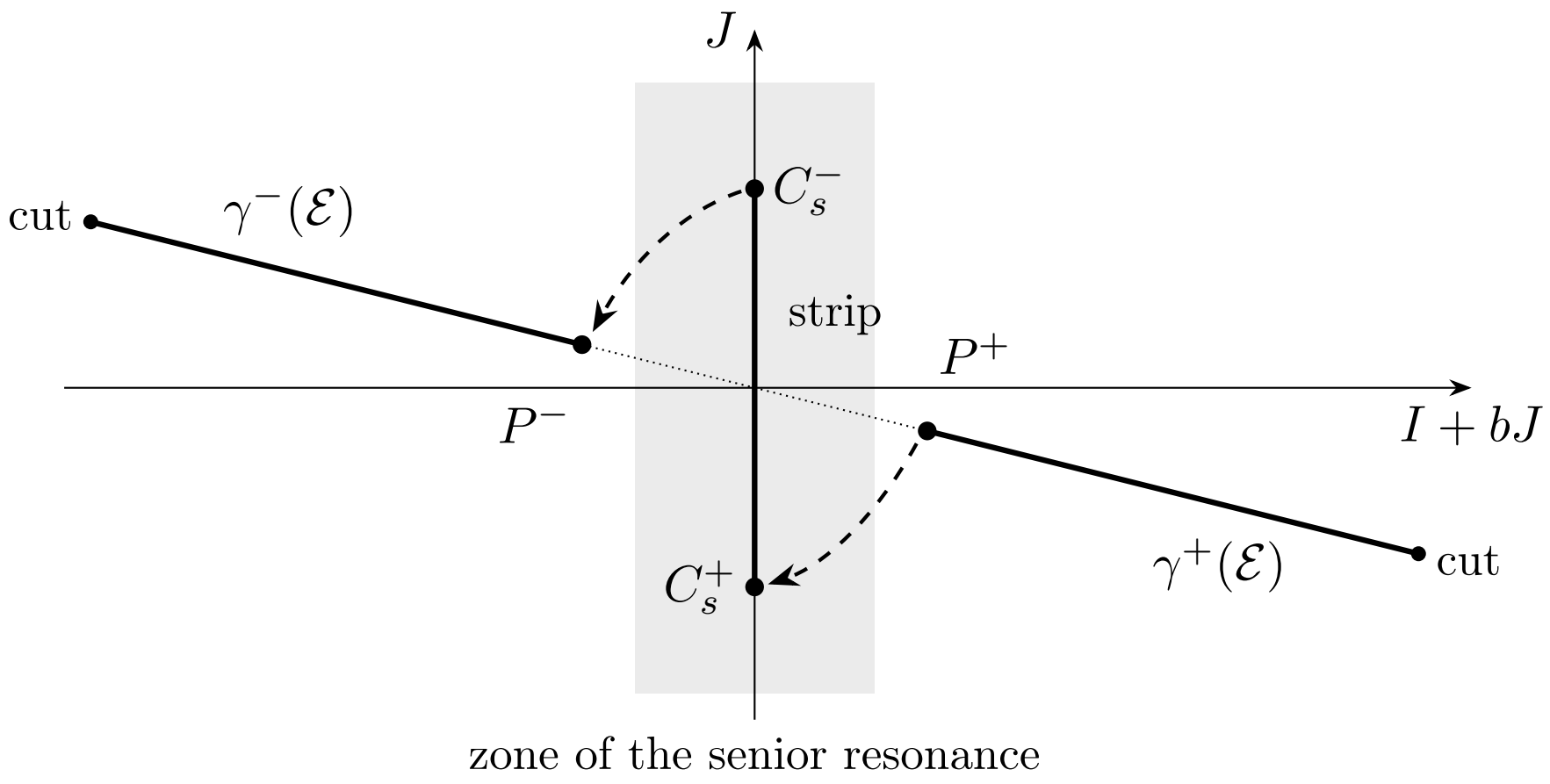
\begin{figure}[t]
\centering
\begin{tikzpicture}[>=Stealth,scale=1.0]
 \fill[gray!16] (-0.9,-2.3) rectangle (0.9,2.3);
 \draw[->] (-5.2,0)--(5.4,0) node[below] {$I+bJ$};
 \draw[->] (0,-2.5)--(0,2.7) node[left] {$J$};
 \draw[very thick] (5.0,-1.25)--(1.3,-0.325);
 \draw[very thick] (-5.0,1.25)--(-1.3,0.325);
 \draw[densely dotted] (1.3,-0.325)--(-1.3,0.325);
 \node[below] at (3.5,-1.0) {$\gamma^+(\cE)$};
 \node[above] at (-3.5,1.0) {$\gamma^-(\cE)$};
 \fill (1.3,-0.325) circle (2pt); \node at (1.66,0.26) {$P^+$};
 \fill (-1.3,0.325) circle (2pt); \node at (-1.66,-0.26) {$P^-$};
 \fill (5.0,-1.25) circle (1.6pt); \node[right] at (5.0,-1.3) {\small cut};
 \fill (-5.0,1.25) circle (1.6pt); \node[left] at (-5.0,1.3) {\small cut};
 \draw[very thick] (0,-1.5)--(0,1.5);
 \fill (0,-1.5) circle (2pt) node[left] {$C_s^+$};
 \fill (0,1.5) circle (2pt) node[right] {$C_s^-$};
 \draw[->,thick,dashed] (1.22,-0.42) .. controls (0.9,-1.0) and (0.5,-1.35) .. (0.1,-1.48);
 \draw[->,thick,dashed] (-0.1,1.48) .. controls (-0.5,1.35) and (-0.9,1.0) .. (-1.22,0.42);
 \node[right] at (0.12,0.55) {\small strip};
 \node at (0,-2.75) {\small zone of the senior resonance};
\end{tikzpicture}
\caption{The passage of a node in the plane of the momenta of the model
\eqref{eq:o-active}, for $b/D>0$ and $D>0$. The inclined line is the edge of the junior row:
on it the junior angle does not rotate. Outside the zone of the senior resonance it carries
the families of periodic orbits $\gamma^\pm$, up to the cuts, where the edge charts take
over. The families end at $P^\pm$; transverse connections \textup{(}dashed; they exist in both
directions, and those of the path are drawn\textup{)} join them with
the orbits $C_s^\pm$ near the old saddle, which lie on the invariant strip along the old
saddle, on the two sides of the junior resonance. At an old-wall node the route arrives along $\gamma^+$, crosses the strip from
$C_s^+$ to $C_s^-$ and leaves along $\gamma^-$; at a free turn it leaves along the strip,
which is continued by the edge of the senior row.}\label{fig:o-node}
\end{figure}

No orbit of a model is claimed to pass along a whole family: a connection lies in one level.
The passage from level to level takes place only in the original system
\textup{(}Section~\ref{sec:o-mechanism}\textup{)}. The proofs \FTs{Part~IV} occupy a hundred
pages. The rotations far from the old saddle are studied through the map of one turn of the
senior angle, which is close to the identity on the junior pairs; those near the old saddle
require a separate analysis of the long passages near the saddle; and the correction\/
$\Psi$ serves to make the homoclinic orbits and the connections transverse, by a count of
dimensions in the space of its coefficients. For the wall model all this is done uniformly in
the data which are not known when the tolerances are fixed. Figure~\ref{fig:o-node} shows how these orbits are
used to cross a node.

\osubsection{The choice of the perturbation}\label{ss:o-choice}
It remains to find perturbations for which the normal forms \eqref{eq:o-edge} and
\eqref{eq:o-node-form} hold along two routes with strong systems which have saddles and
loops and with the models of \oref{thm:o-models}, in every open set of directions and
on a whole sector.

\begin{ostat}{theorem}{thm:o-prep}{preparation}{\simp}
Let $H\in\fH$, $L\in\cL(H)$, let $E_*$ be a reference energy, and let $O'\subset\Sph(X)$ be
open and nonempty. There are a real trigonometric polynomial $B_*$ with the direction in
$O'$, two routes as in \oref{thm:o-routes} for the old rows of its old
part, a
neighbourhood $O\subset O'$ of the direction of $B_*$, an interval\/ $\cI\ni E_*$ and a
number $\bar a>0$ such that for every $F\in\Sect(O,\bar a)$ and every $E\in\cI$ the reduced
system of $H+F$ on the level $E$ has
\begin{itemize}[leftmargin=*]
\item at the points of the continued routes outside the neighbourhoods of the nodes, the
normal form \eqref{eq:o-edge} with a strong system which has a saddle and transverse
homoclinic loops;
\item at the nodes, the normal form \eqref{eq:o-node-form} whose model is a model
\eqref{eq:o-active} or \eqref{eq:o-wall} with the properties of
\oref{thm:o-models};
\end{itemize}
and the two descriptions overlap near the cuts. The errors of the normal forms are below
thresholds which are determined by the corresponding models, and the interval\/ $\cI$ does not
depend on the amplitude of $F$.
\end{ostat}

For $n=3$ the function $B_*$ is
\begin{equation}\label{eq:o-B}
 B_*=V_0+\sum_{\kappa}t_\kappa\,P_\kappa(p)\cos(2\pi\kappa\cdot\theta)
 +\sum_a\ell_a(p)\,\sigma_a\,\Psi_a\bigl(h_a\cdot\theta-\phi_a,\ l_a\cdot\theta\bigr),
\end{equation}
and it is constructed in the following order \FT{Theorem}{thm:prep-three}.
\begin{enumerate}[label=\textup{(\arabic*)},leftmargin=*]
\item \emph{The old part.} A trigonometric polynomial $V_0$ with the direction in $O'$
\textup{(}the trigonometric polynomials are dense in\/ $\cA_\sigma$\textup{)}. Its harmonics
are present whether we want them or not; their directions are the old rows, and the routes
are constructed \emph{after} them, by \oref{thm:o-routes}. At the old-wall nodes the
resonant part of $V_0$ is the potential of the senior pair.
\item \emph{One harmonic for every row $\kappa$ of the routes}, which makes the strong system
of the edges of $\kappa$ a pendulum. Since nothing can be localized, this harmonic is present
everywhere; its coefficient is a \emph{cancellation polynomial} $P_\kappa(p)$, which has the
required sign on the edges of $\kappa$ and vanishes to the third order at the finitely many
points of the other edges at which $\kappa$ is resonant
\textup{(}\oref{thm:o-routes}(d)\textup{)}.
\item \emph{The strengths $t_\kappa$}, chosen from the senior rows to the junior ones: each of
them is small after the strengths of the senior rows. The strength of the junior row of a
node is the strength $\eta$ of its model.
\item \emph{The cuts} $e_a$ of the models of the nodes, large after the strengths.
\item \emph{The corrections}\/ $\Psi_a$ of the models, small after the cuts. They enter with
the \emph{interpolation polynomials} $\ell_a(p)$, equal to one at the node $a$ and to zero at
the other nodes, so that the model at every node is exactly its corrected model, whatever the
other corrections are.
\item \emph{The sector}: the neighbourhood $O$, the interval\/ $\cI$ and the bound $\bar a$,
small after all the preceding objects.
\end{enumerate}
For $n\ge4$ the edges have $l\ge2$ strong pairs, and a single harmonic does not suffice. The
perturbation has the form \eqref{eq:o-F}: the \emph{new part} $V_1$ is first prescribed along
the two routes as a smooth function with a compact support in the actions, so that the strong
systems of the edges have saddles and are covered by finitely many intervals with transverse
loops, and that near the nodes they are the potentials dictated by the models
\FT{Section}{sec:edge-potentials}. Then $V_1$ is replaced by a trigonometric polynomial $V_2$
which approximates it in $C^{k_0}$ with an accuracy $\xi$ fixed \emph{before} the relative
strength $\vartheta$, and which coincides with it \emph{exactly} on the tori over the
old-wall nodes; there the required accuracy becomes known only after $\vartheta$, the cut
and the correction. Finally $B_*=V_0+\vartheta V_2+B_1$, where $B_1$ carries the corrections
of the old walls \FT{Theorem}{thm:prep-higher}.

\begin{center}\small
\begin{tabular}{@{}llll@{}}
\hline
Place of a route & Unit of action & Slow pairs & Model\\
\hline
edge, $n=3$ & $\sqrt\lambda$ & $1$ strong & pendulum of strength $t_\kappa$, times a twist\\
edge, $n\ge4$ & $d=\sqrt{\lambda\vartheta}$ & $l$ strong & strong system $(\mathsf K,V_s)$,
times a twist\\
node, $n=3$ & $\sqrt\lambda$ & $2$ & two active angles \eqref{eq:o-active}\\
old-wall node, $n\ge4$ & $\sqrt\lambda$ & $1+l$ & wall model \eqref{eq:o-wall},
$\eta=\vartheta$\\
free turn, $n\ge4$ & $\varkappa\,d$ & $2$ after an elimination & two active angles
\eqref{eq:o-active}\\
\hline
\end{tabular}
\end{center}

Three points of this construction replace the localization which is not available for
analytic functions. First, every harmonic acts along the whole of both routes, and its
effect at the places for which it is not intended is either removed by averaging, when it is
not resonant there, or cancelled by the choice of its coefficient. Secondly, the models of
the nodes are realized exactly at the centres of the nodes, by interpolation in the actions,
so that the error of a normal form at a node is of the order of the unit of action, however
small the parameters of the model are. Thirdly, three norms play different roles: the norm
of\/ $\cA_\sigma$ only keeps the direction in the given open set, the real norms $C^k$
measure the errors on the edges, and at the nodes the values on single tori matter.

\osection{The mechanism along a route}\label{sec:o-mechanism}

This section corresponds to Part~VI\ofF. For a perturbation $F$ of the sector and
an energy $E\in\cI$ of \oref{thm:o-prep} we consider the level\/
$\Lambda_{F,E}=\{H+F=E\}$ and, for each of the two routes, its \emph{regular domain}\/
$\Reg^\varrho\subset\Lambda_{F,E}$: the part of the level which lies over a fixed
neighbourhood of the route in $U^\varrho$. The two regular domains lie over disjoint sets of
actions. Everything in this section concerns one route and its regular domain\/ $\Reg$.

\osubsection{Chains}\label{ss:o-chains}
A \emph{cycle} is a periodic orbit in\/ $\Reg$; it is \emph{hyperbolic} if none of its $2n-2$
multipliers lies on the unit circle. Its \emph{action} is\/
$\mathcal A(\gamma)=\oint_\gamma p\cdot d\theta$. For a hyperbolic cycle $\gamma$ let
$W^s_{\Reg}(\gamma)$ be the set of the points whose forward orbits stay in\/ $\Reg$ and tend
to $\gamma$, and similarly $W^u_{\Reg}(\gamma)$.

\begin{ostat}{definition}{def:o-chain}{}{}
A \emph{link} from $\gamma_1$ to $\gamma_2$ is a point of\/
$W^u_{\Reg}(\gamma_1)\cap W^s_{\Reg}(\gamma_2)$ at which these sets are transverse in the
level. The pair $(\gamma_1,\gamma_2)$ is a \emph{transfer pair} if every neighbourhood of
every point of\/ $W^s_{\Reg}(\gamma_1)$ meets $W^s_{\Reg}(\gamma_2)$. A \emph{chain} is a
finite sequence of hyperbolic cycles $\gamma_0,\dots,\gamma_N$ in which every pair
$(\gamma_{i-1},\gamma_i)$ is a transfer pair.
\end{ostat}

Two cycles joined by a link form a transfer pair, by the inclination lemma. The weaker
notion is needed at the folds, where no heteroclinic orbit is constructed.

\begin{ostat}{theorem}{thm:o-orbit}{a chain gives an orbit}{}
Let $\gamma_0,\dots,\gamma_N$ be a chain in\/ $\Reg$, and let\/ $\mathcal V_i$ be open subsets
of the level which meet $\gamma_i$. Then there is an orbit in\/ $\Reg$ which visits\/
$\mathcal V_0,\dots,\mathcal V_N$ in this order.
\end{ostat}

Thus condition \oC{2} is reduced to the construction of a chain from a cycle over $D_1$ to
a cycle over $D_2$.

\osubsection{Twist charts, rings and anchors}\label{ss:o-rings}
By \oref{thm:o-hyp}, near a point of an edge the level contains an invariant manifold
of dimension three with coordinates $(s,a,p)$, the time and the weak pair, on which the
system is Hamiltonian with a Hamiltonian\/ $\mathsf h(p)+g(s,a,p)$, where
$0<\mathsf t_-\le\mathsf h''\le\mathsf t_+$ and $g$ is small. Together with its strong
stable and unstable fibres and with the relation between the action form $p\cdot d\theta$ and
the form $p\,da-(\mathsf h+g)\,ds$, this structure is called a \emph{twist chart}
\FT{Definition}{def:ring-twist}. The same structure exists near a family of hyperbolic
periodic orbits with a twist of a model of a node
\FT{Proposition}{prop:ring-family}. The map $f$ of one turn of the clock on the manifold,
the \emph{step}, is an exact twist map of an annulus\/ $\T\times\mathsf P$.

\begin{ostat}{theorem}{thm:o-kam}{invariant circles}{\simp}
There is an integer $k_{\mathrm K}$ such that, if $g$ is small enough in $C^{k_{\mathrm K}}$
in terms of\/ $\mathsf t_\pm$ and of a bound for\/ $\mathsf h''$ in $C^{k_{\mathrm K}-1}$,
uniformly in the step $d\in(0,1]$, then the step $f$ has a family of invariant circles which
are graphs over the angle, are close to the circles\/ $\{p=p_\circ\}$ and depend on $p_\circ$
in a Lipschitz way, for $p_\circ$ in a closed set whose complement in any given interval has
a small relative measure.
\end{ostat}

This is a theorem of the type of Kolmogorov, Arnold and Moser for maps of finite smoothness.
It is proved in \FTn{Section}{sec:kam} by a Newton iteration, together with
its analogue for the folds \textup{(}Section~\ref{ss:o-tuned}\textup{)}; no theorem on
invariant circles is taken from the literature. Two of these circles bound an invariant
annulus, a \emph{ring}\/ $\fA$. Since a ring is invariant, every orbit of $f$ in it is an
orbit of the Hamiltonian system which stays in\/ $\Reg$ for all times.

Inside a ring the theory of Aubry and Mather is used, in the form of the discrete weak KAM
theory; it is developed from the generating function of the step in
\FTn{Section}{sec:twist}. To every number $c$, a \emph{class}, there correspond a rotation
number $\rot(c)$, which is a continuous nondecreasing function of $c$, and a \emph{backward}
and a \emph{forward solution} $U^\mp_c$, whose calibrated half-orbits are orbits of the ring.
The level is said to satisfy the \emph{periodic exclusions} if:
\begin{enumerate}[label=\textup{(Pe\arabic*)},leftmargin=*]
\item\label{oPe1} no multiplier of a cycle in\/ $\Reg$ is a root of unity;
\item\label{oPe2} $k\,\mathcal A(\gamma)\ne k'\,\mathcal A(\gamma')$ for different cycles
$\gamma\ne\gamma'$ in\/ $\Reg$ and positive integers $k,k'$;
\item\label{oPe3} every point of\/ $W^u_{\Reg}(\gamma_1)\cap W^s_{\Reg}(\gamma_2)$, for
hyperbolic cycles $\gamma_1,\gamma_2$ in\/ $\Reg$, is a link.
\end{enumerate}
Under \ref{oPe1}, \ref{oPe2} a rational value $M/q$ of the rotation number is taken on an
interval of classes with nonempty interior, a \emph{plateau}, and for the interior classes
of the plateau the minimizing periodic orbit of the type $(M,q)$ is unique and hyperbolic
\FT{Proposition}{prop:ring-classes}: the minimized sum of the generating function is, up to a
constant, a multiple of the action of the cycle, so \ref{oPe2} gives the uniqueness and
\ref{oPe1} the nondegeneracy. This cycle of the level is the \emph{anchor} of the class. The
anchors are the vertices of the chains.

\begin{figure}[t]
\centering
\begin{tikzpicture}[>=Stealth,scale=1.0]
 \begin{scope}
  \draw[thick] plot[smooth] coordinates {(0,0.15) (1.2,0.28) (2.4,0.12) (3.6,0.02) (4.8,0.15)};
  \draw[thick] plot[smooth] coordinates {(0,3.1) (1.2,3.0) (2.4,3.15) (3.6,3.22) (4.8,3.1)};
  \draw plot[smooth] coordinates {(0,1.65) (1.2,1.8) (2.4,1.62) (3.6,1.5) (4.8,1.65)};
  \node[right] at (4.8,1.65) {$\Gamma_c$};
  \draw[thin,gray] (0,0.15)--(0,3.1) (4.8,0.15)--(4.8,3.1);
  \foreach \x in {0.9,2.5,4.1} \fill (\x,0.95) circle (1.8pt);
  \foreach \x in {1.5,3.7} \fill (\x,2.45) circle (1.8pt);
  \foreach \x in {0.5,1.7,2.9,4.1} \draw[fill=white] (\x,0.5) circle (1.8pt);
  \node[left] at (0,0.95) {$\gamma_u$};
  \node[left] at (0,2.45) {$\gamma_v$};
  \node[left] at (0,0.5) {$\gamma_{u'}$};
  \draw[->,thick] (2.92,0.57) .. controls (2.85,0.75) and (2.65,0.85) .. (2.58,0.9);
  \draw[->] (-0.9,1.2)--(-0.9,2.2) node[above] {$p$};
  \node at (2.4,-0.35) {\small the ring\/ $\fA$};
 \end{scope}
 \begin{scope}[xshift=7.6cm,yshift=1.6cm]
  \fill (0,0) circle (2pt);
  \draw[thick,decoration={markings,mark=at position 0.3 with {\arrow{Stealth}},
    mark=at position 0.75 with {\arrow{Stealth}}},postaction={decorate}]
    (0,0) .. controls (1.2,1.5) and (3.4,1.3) .. (3.4,0) .. controls (3.4,-1.3) and (1.2,-1.5) .. (0,0);
  \draw[very thick] (3.0,0)--(3.8,0);
  \node[right] at (3.8,0) {$\mathcal S$};
  \node[above] at (1.5,1.15) {\small unstable side};
  \node[below] at (1.5,-1.15) {\small stable side};
  \node[right] at (0.3,0) {\small saddle};
  \node at (1.8,-1.95) {\small the loop of the strong system};
 \end{scope}
 \draw[->,dashed,thick] (2.6,1.0) .. controls (4.6,0.6) and (6.3,0.9) .. (7.45,1.5);
 \draw[->,dashed,thick] (7.45,1.75) .. controls (6.3,2.6) and (5.0,2.8) .. (3.8,2.5);
\end{tikzpicture}
\caption{Links between anchors. Left: a ring, bounded by two invariant circles, with the
anchors of several classes \textup{(}periodic orbits of the step\textup{)}. Anchors of close
classes which are not separated by an invariant circle, such as $\gamma_{u'}$
\textup{(}open circles\textup{)} and $\gamma_u$, are joined inside the ring. An
invariant circle\/ $\Gamma_c$ is not crossed by the orbits of the ring. Right: the orbit which
joins $\gamma_u$ to $\gamma_v$ leaves the invariant manifold along a strong unstable fibre,
follows a homoclinic loop, crosses the section\/ $\mathcal S$ and returns along a strong
stable fibre.}\label{fig:o-passage}
\end{figure}
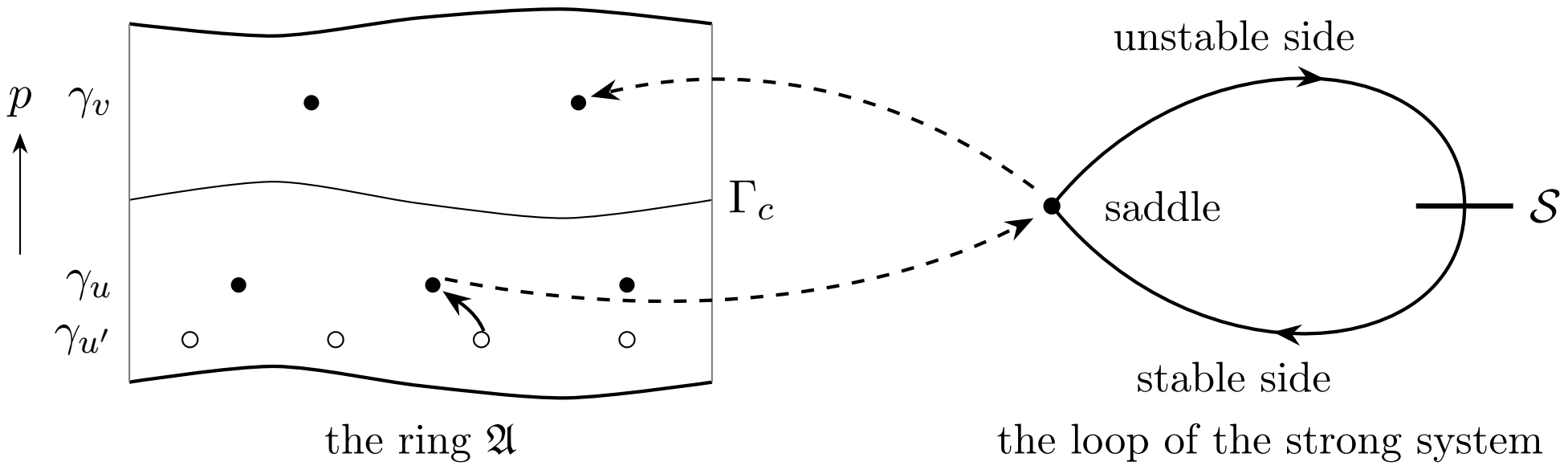

\osubsection{Links between anchors of close classes}\label{ss:o-links}
Let $c$ be a class well inside a ring. There are two cases
\textup{(}Figure~\ref{fig:o-passage}\textup{)}.

\emph{The solutions $U^-_c$ and $U^+_c$ differ by more than a constant.} Then for all the
classes $u,v$ close to $c$ there is an orbit of the ring whose past is a calibrated
half-orbit of class $u$ and whose future is a calibrated half-orbit of class $v$; it is
found as a minimum point of the function $U^-_u-U^+_v$
\FT{Proposition}{prop:tw-connection}. If $u$ and $v$ are interior classes of plateaux, this
orbit is asymptotic to the anchor of $u$ in the past and to the anchor of $v$ in the future.

\emph{The solutions coincide up to a constant.} Then the ring contains an invariant circle\/
$\Gamma_c$ of class $c$, which no orbit of the ring crosses. The orbit must leave the ring.
It departs along a strong unstable fibre, follows a homoclinic loop of the saddle of the
strong system \textup{(}on an edge\textup{)} or the homoclinic orbit of the family of cycles
\textup{(}near a node\textup{)}, and returns along a strong stable fibre. Let\/ $\mathcal S$
be a section placed in the middle of the loop; it has the dimension $2m$ and carries
coordinates $(Q,\lambda)$, positions and momenta, in which the form induced by
$p\cdot d\theta$ is $\lambda\cdot dQ$ up to a closed form. The points of\/ $\mathcal S$ which
lie on the unstable fibres of the manifold form a submanifold\/ $\mathcal W^-$ of dimension
$m+1$, the \emph{trace} of the unstable side. Every point of it has a \emph{label}: the point
of the annulus on whose fibre it lies in the past; and the points of the trace are
parametrized by their position $Q$ and by the momentum of the label. Similarly for the
stable side, with the trace\/ $\mathcal W^+$. The \emph{meeting set}\/
$\mathcal W^-\cap\mathcal W^+$ consists of the points of the section through which an orbit
passes from the manifold to itself; such a point has two labels $\pi_-$ and $\pi_+$, and
$\pi_-\mapsto\pi_+$ is the scattering correspondence. A meeting whose past label is the end
of a calibrated half-orbit of class $u$ and whose future label is the beginning of one of
class $v$ is obtained from an interior minimum point of a function of $Q$, which is built
from the actions of the two half-orbits between the labels and the section and from the
values of $U^-_u$ and $U^+_v$ at the labels. The hypotheses on the loop and on the
section which make this construction possible are collected in the notion of a
\emph{passage} \FT{Definition}{def:ps-passage}.

A variational argument gives the existence of the minimum point and nothing about its
position: one has to show that the minimum is not attained only on the boundary of the
domain of the function. This is where the second group of exclusion hypotheses enters. Under
the first of them,
\begin{enumerate}[label=\textup{(M\arabic*)},leftmargin=*]
\item\label{oM1} the traces\/ $\mathcal W^-$ and\/ $\mathcal W^+$ are transverse in the
section at the meetings,
\end{enumerate}
the meeting set is a surface\/ $\fM$ with two maps $\pi_\pm$ to the annulus such that
$\pi_+^*\omega=\pi_-^*\omega$ for the area form $\omega$. The remaining hypotheses concern
the singular set\/ $\Sigma$ of these maps and the \emph{return words}, the compositions of
powers of the step $f$ and of the local branches $S=\pi_+\circ\pi_-^{-1}$ of the scattering
correspondence:
\begin{enumerate}[label=\textup{(M\arabic*)},leftmargin=*,start=2]
\item\label{oM2} $\Sigma$ is empty or a curve;
\item\label{oM3} outside a discrete set, the restrictions of $\pi_\pm$ to\/ $\Sigma$ are
immersions;
\item\label{oM4} the images of\/ $\Sigma$ under $\pi_\pm$ have no tangencies with their own
images under the iterates of $f$;
\end{enumerate}
\begin{enumerate}[label=\textup{(K\arabic*)},leftmargin=*]
\item\label{oK1} a fixed point of a nontrivial return word has no multipliers which are roots
of unity;
\item\label{oK2} a point which is fixed by a nontrivial return word is not attracted, under
the iterates of a nontrivial return word, to a hyperbolic fixed point of the latter other
than itself.
\end{enumerate}
The hypotheses \ref{oM4}, \ref{oK1}, \ref{oK2} are imposed in a local form, on pieces of the
surface on which the time varies by less than one step; globally they cannot hold, because
the surface is invariant under the shift of the time by the step. From these hypotheses a
topological statement is derived \FT{Theorem}{thm:wd-compact}: if both labels of the points
of a compact connected set of meetings lie on an invariant circle with an irrational rotation
number, then each of the two sets of labels lies in the closure of one gap of the minimal set
of the circle. It implies that the set of the minimum points is separated from the boundary
\FT{Proposition}{prop:ps-gap}.

\begin{ostat}{theorem}{thm:o-links}{links}{}
Let a twist chart, a ring and a passage for a compact interval\/ $\mathsf C$ of classes be
given. If\/ $\Reg$ satisfies \ref{oPe1}--\ref{oPe3} and the passage satisfies
\ref{oM1}--\ref{oM4}, \ref{oK1}, \ref{oK2}, then every class of\/ $\mathsf C$ has a
neighbourhood such that the anchors of any two interior classes of rational plateaux in it
either coincide or are joined by links in both directions.
\end{ostat}

Since the interior classes of plateaux are dense, any two anchors of the classes of\/
$\mathsf C$ are joined by a chain.

\osubsection{Along an edge and through a node}\label{ss:o-route-chains}
A \emph{station} is a point of an edge of the route, outside the neighbourhoods of the nodes,
with its twist chart and a ring; its anchors are the anchors of the classes of a fixed
interval. The stations are placed along the edge at distances of the order of the unit of
action $d$, and two neighbouring stations have a \emph{common} anchor: the minimizing cycles
of the same type found in two overlapping charts coincide, by \ref{oPe2}
\FT{Section}{sec:common}.

\begin{ostat}{theorem}{thm:o-edges}{chains along an edge}{\simp}
Let a part of an edge of the route lie outside the neighbourhoods of the nodes and of the
fold points. If\/ $\Reg$ satisfies
the periodic exclusions and the passages of finitely many stations along this part satisfy
\ref{oM1}--\ref{oM4}, \ref{oK1}, \ref{oK2}, then every anchor of every station on this part
is joined to every anchor of every other one by a chain in\/ $\Reg$.
\end{ostat}

The number of the stations is of order $1/d$ and tends to infinity as the amplitude of the
perturbation tends to zero. This does not affect the thresholds: they are fixed for single
charts and for pairs of neighbouring charts, and nothing accumulates along the chain, because
consecutive stations share a cycle and not an approximation to one.

At a node the properties of the model \textup{(}\oref{thm:o-models}\textup{)} are
transferred to the level. The families of periodic orbits of the model give twist charts,
whose anchors are joined by chains as above, the passages being provided by the transverse
homoclinic orbits of the families. A transverse connection between two families gives an
\emph{arrow}, which yields a link between an anchor of one family and an anchor of the other.
The invariant manifold near the old saddle gives one more twist chart, the \emph{strip}. At
the cut the anchors of the family of the model are identified with the anchors of the
station of the edge. The passage of a node is then the path of Figure~\ref{fig:o-node}.

\begin{ostat}{theorem}{thm:o-route-chains}{chains along a route}{\simp}
Let two stations of a route be given such that the part of the route between them contains no
fold point and, outside the neighbourhoods of the nodes, its twist is bounded from below by a
constant fixed in advance. Then there are finite collections of passages and arrows, the
\emph{admissible systems}, such that if the level has no violations for one of them, then
every anchor of the first station is joined to every anchor of the second one by a chain in
the regular domain of the route.
\end{ostat}

Here the level \emph{has no violations} for a system if\/ $\Reg$ satisfies
\ref{oPe1}--\ref{oPe3}, every passage of the system satisfies \ref{oM1}--\ref{oM4},
\ref{oK1}, \ref{oK2}, and every arrow satisfies \ref{oK1}, \ref{oK2} in a local form
\FT{Definition}{def:nodes-system}. With \oref{thm:o-orbit} this gives condition
\oC{2} for the routes without fold points \FT{Theorem}{thm:dyn-main}. For a route with
fold points it reduces \oC{2} to the following statement about every fold, which is the
subject of the next section: \emph{there are stations on the two sides of the fold and
anchors $\gamma_P$, $\gamma_Q$ of these stations which form a
transfer pair.}

All the results of this section are conditional on the exclusion hypotheses, and their
constants depend on the perturbation and on the energy; this is why the proof gives no
estimate of the time.

\osection{Folds}\label{sec:o-folds}

This section corresponds to Part~VII\ofF. It completes the conditions \oC{1}
and \oC{2}. The folds are the price of the absence of convexity, and their passage is the
part of the proof which differs most from the known mechanisms.

\begin{figure}[t]
\centering
\begin{tikzpicture}[>=Stealth,scale=1.0]
 \begin{scope}
  \draw[->] (-0.2,0)--(4.6,0) node[below] {$J$};
  \draw[->] (0,-0.2)--(0,3.5) node[left] {$\Omega$};
  \draw[thick] plot[domain=0.7:3.7,samples=40] (\x,{2.6-0.7*(\x-2.2)*(\x-2.2)});
  \draw[gray] plot[domain=0.7:3.1,samples=40] (\x,{2.05-0.7*(\x-1.9)*(\x-1.9)});
  \draw[gray] plot[domain=0.8:4.2,samples=40] (\x,{3.15-0.7*(\x-2.5)*(\x-2.5)});
  \draw[dashed] (0,2.6)--(4.4,2.6);
  \node[left] at (0,2.6) {$\omega_f(E)$};
  \draw[dashed] (2.2,0)--(2.2,2.6);
  \node[below] at (2.2,0) {$J_f(E)$};
  \node at (1.0,0.55) {\small twist${}>0$};
  \node at (3.55,0.55) {\small twist${}<0$};
 \end{scope}
 \begin{scope}[xshift=6.6cm]
  \fill[gray!14] plot[smooth] coordinates {(0,2.08) (1.3,2.22) (2.6,2.06) (3.9,2.03) (5.2,2.08)}
    -- plot[smooth] coordinates {(5.2,3.0) (3.9,3.05) (2.6,3.03) (1.3,2.95) (0,3.0)} -- cycle;
  \draw[thick] plot[smooth] coordinates {(0,0.1) (1.3,0.2) (2.6,0.05) (3.9,0.0) (5.2,0.1)};
  \draw[thick] plot[smooth] coordinates {(0,3.3) (1.3,3.2) (2.6,3.35) (3.9,3.4) (5.2,3.3)};
  \draw[very thick] (0,1.7)--(5.2,1.7);
  \node[right] at (5.2,1.7) {$\Gamma_0$};
  \draw[gray] plot[smooth] coordinates {(0,1.95) (1.3,1.98) (2.6,1.93) (3.9,1.94) (5.2,1.95)};
  \draw[gray] plot[smooth] coordinates {(0,1.45) (1.3,1.42) (2.6,1.47) (3.9,1.46) (5.2,1.45)};
  \draw plot[smooth] coordinates {(0,2.08) (1.3,2.22) (2.6,2.06) (3.9,2.03) (5.2,2.08)};
  \node[right] at (5.2,2.1) {$\Gamma$};
  \draw plot[smooth] coordinates {(0,3.0) (1.3,2.95) (2.6,3.03) (3.9,3.05) (5.2,3.0)};
  \node[right] at (5.2,3.0) {$C_{\mathrm i}$};
  \draw plot[smooth] coordinates {(0,0.45) (1.3,0.5) (2.6,0.42) (3.9,0.4) (5.2,0.45)};
  \node[right] at (5.2,0.45) {$C_{\mathrm o}$};
  \draw[thin] (1.6,0.3)--(1.6,3.1);
  \draw[thin] plot[domain=0.3:3.1,samples=30] ({1.6+0.6*(\x-1.7)*(\x-1.7)},\x);
  \foreach \y in {0.6,1.0,2.4,2.8}
    \draw[->,thin] (1.6,\y)--({1.6+0.6*(\y-1.7)*(\y-1.7)},\y);
  \node at (3.9,2.55) {$\mathfrak V$};
  \node at (2.6,-0.4) {\small the fold ring\/ $\fA_{\mathrm f}$};
  \node at (-0.45,2.6) {$r$};
 \end{scope}
\end{tikzpicture}
\caption{Left: the weak frequency of an edge near a fold point, on three levels; on the tuned
level \textup{(}black\textup{)} its extremum $\omega_f(E)$ equals $\beta+d^2z(\beta)$. Right: the fold ring on a tuned level, in the
central chart. The arrows show the displacement of the angle relative to the rotation of the
central circle\/ $\Gamma_0$: the twist has opposite signs on the two halves. In the proof by
contradiction, $C_{\mathrm i}$ and $C_{\mathrm o}$ are invariant circles at the entrance and
at the exit, $\Gamma$ is the barrier \textup{(}drawn between\/ $\Gamma_0$ and $C_{\mathrm i}$;
it may also be\/ $\Gamma_0$ or lie on the other side\textup{)} and\/ $\mathfrak V$ the allowed
region.}\label{fig:o-fold}
\end{figure}
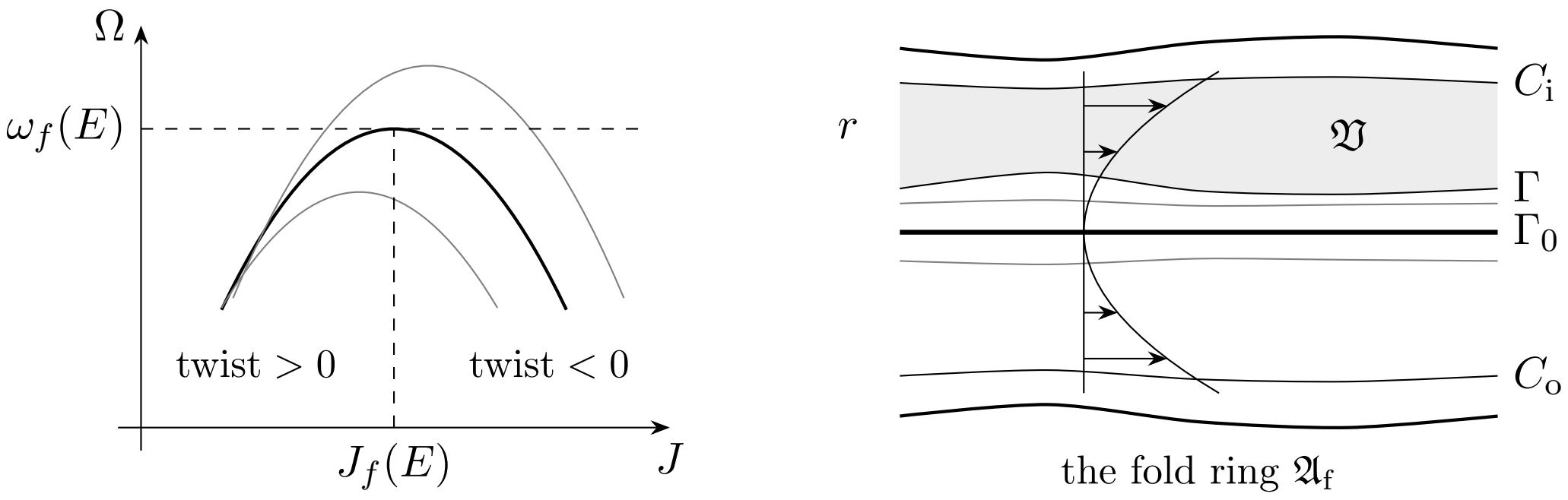

\osubsection{The two difficulties}\label{ss:o-fold-problem}
Let $p_f$ be a fold point of an edge of a route. By \oref{lem:o-edge} the weak frequency\/
$\Omega(J,E)$ of the edge has on every level $E$ near $E_*$ a nondegenerate extremum at
$J=J_f(E)$, with the value $\omega_f(E)$, and $\omega_f'\ne0$
\textup{(}Figure~\ref{fig:o-fold}, left\textup{)}. The twist of the step of the invariant
manifold over the weak pair vanishes at $J_f(E)$ and changes its sign there. Two things fail.

First, the theorem on invariant circles and the theory of Aubry and Mather of
Section~\ref{sec:o-mechanism} require a twist. Moreover, the rotation numbers of the
invariant circles on the two sides of the fold lie on one side of $\omega_f(E)$, and a circle
with the rotation number $\omega_f(E)$ itself would separate the two sides.

Secondly, the orbit must cross the place of this circle, and the variational construction of
the passage through a loop \textup{(}Section~\ref{ss:o-links}\textup{)} uses the twist in an
essential way.

\osubsection{The fold chart and the tuned levels}\label{ss:o-tuned}
Around a fold point one chart is constructed over a strip of a fixed width in $J$, the
\emph{fold chart} \FT{Proposition}{prop:fc-chart}. It has all the properties of a twist chart
except the lower bound for the twist: an invariant manifold with strong fibres and a step
$f$, which is an exact map of an annulus. On every level near $E_*$ the step has an invariant
annulus bounded by two invariant circles on the two sides of the fold, the \emph{fold
ring}\/ $\fA_{\mathrm f}$; near its two ends the fold chart restricts to twist charts which
have common anchors with the stations of the edge. Near the fold point the step has, in the
unit $d$ and in a suitable angle $Y$, the normal form
\begin{equation}\label{eq:o-fold-map}
 (Y,p)\longmapsto\Bigl(Y+\omega_f(E)+d^2\bigl(a_0+\tfrac12\,c\,p^2\bigr)+\dots,\ \ p+\dots\Bigr),
 \qquad c=c(E)\ne0 ,
\end{equation}
with an error which tends to zero when the sector is narrowed and the amplitude decreases
\FT{Proposition}{prop:fc-centre}.

An invariant circle with a prescribed rotation number $\beta$ and with zero twist exists only
on special levels. The energy enters \eqref{eq:o-fold-map} through the fold frequency, and it
is used as the parameter of the following theorem.

\begin{ostat}{theorem}{thm:o-tuned}{the tuned ring}{\simp}
Let $g$ be the inverse function of $\omega_f$. For every $\beta$ in the set\/ $\cD_q$ of
\eqref{eq:o-dioph} which is a value of $\omega_f$ on\/ $\cI$ there is a number $z(\beta)$,
with
\[
 |z(\beta)|\le C_z,\qquad|z(\beta)-z(\beta')|\le C_z\,d^{-3/2}\,|\beta-\beta'|,
\]
such that on the \emph{tuned} level $E=g\bigl(\beta+d^2z(\beta)\bigr)$ the step of the fold
chart has the following structure.
\begin{enumerate}[label=\textup{(\arabic*)},leftmargin=*]
\item \emph{The central circle.} There is an invariant circle\/ $\Gamma_0$ inside the fold
ring on which the step is conjugate to the rotation by $\beta$ and whose mean twist is zero.
\item \emph{The central chart.} There are area-preserving coordinates $(\theta,r)$ on the
fold ring in which\/ $\Gamma_0=\{r=r_0\}$ and the lift $(\theta_1,r_1)$ of the step satisfies
\[
 \sign\partial_r\theta_1=\sign c\cdot\sign(r-r_0)\qquad(r\ne r_0):
\]
the twist is strict and of opposite signs on the two halves of the ring.
\item \emph{Approximating circles.} On each side of\/ $\Gamma_0$ there is a sequence of
invariant circles with irrational rotation numbers which converge to\/ $\Gamma_0$.
\item The two end rings lie on different sides of\/ $\Gamma_0$.
\end{enumerate}
\end{ostat}

The circle is obtained from a theorem on invariant circles with zero mean twist for a family
of maps depending on a parameter \FT{Theorem}{thm:km-fold}, proved by the same Newton
iteration as \oref{thm:o-kam}; the correction $z(\beta)$ is found together with the
circle.

\osubsection{The common energy}\label{ss:o-energy}
The two routes contain several folds, and the orbit lies on one level: one energy must be
tuned for all the folds at once.

\begin{ostat}{theorem}{thm:o-energy}{the sets $M_F$}{\simp}
If the interval\/ $\cI\ni E_*$ is short and the amplitude is small, then for every $F$ of the
sector there is a compact set $M_F\subset\cI$ with\/ $|M_F|>\frac34|\cI|$ such that every
$E\in M_F$ is tuned for every fold of the two routes. On the levels $E\in M_F$ the two routes
carry all the objects of Sections~\textup{\ref{sec:o-prep}}, \textup{\ref{sec:o-mechanism}}
and of \oref{thm:o-tuned}. This is condition \oC{1}.
\end{ostat}

The proof is short. For the fold number $i$ let $K_i=\{e\in\cI:\ \omega_i(e)\in\cD_q\}$; by
\eqref{eq:o-dioph} these sets fill most of\/ $\cI$ if\/ $\cI$ is short. The tuned energies of
the fold $i$ are the points
\[
 \Phi_i(e)=g_i\bigl(\omega_i(e)+d^2z_i(\omega_i(e))\bigr),\qquad e\in K_i ,
\]
and by the bounds of \oref{thm:o-tuned} the map\/ $\Phi_i$ differs from the identity
by at most $Cd^2$, with a Lipschitz constant of the difference at most $C\sqrt d$. Hence
$|\cI\setminus\Phi_i(K_i)|\le|\cI\setminus K_i|+C\sqrt d\,|\cI|+2Cd^2$, and
$M_F=\cI\cap\bigcap_i\Phi_i(K_i)$. The sets $M_F$ depend on $F$ in an uncontrolled way; the
exclusion property requires nothing of this dependence.

\osubsection{The passage of a fold}\label{ss:o-passage}
At the two ends of the fold strip there are stations of the edge, the \emph{end stations}. A
\emph{fold passage} is the analogue for the fold chart of a passage through a loop of the
strong system. Its meeting surface has two label maps $\pi_\pm$ with
$\pi_+^*\omega=\pi_-^*\omega=\mathsf j\,\nu$ for an area form $\nu$ on the surface, and the
singular set is\/ $\Sigma=\{\mathsf j=0\}$. One more exclusion hypothesis is needed:
\begin{enumerate}[label=\textup{(M5)},leftmargin=*]
\item\label{oM5} outside a discrete set, the restrictions of $\pi_\pm$ to\/ $\Sigma$ are
immersions and $d\mathsf j\ne0$ on\/ $\Sigma$: both label maps have simple folds along\/
$\Sigma$.
\end{enumerate}

\begin{ostat}{theorem}{thm:o-transfer}{the passage of a fold}{}
Let $E\in M_F$, let a fold of a route and a fold passage for it be given, and suppose that
the regular domain satisfies \ref{oPe1}--\ref{oPe3} and the fold passage satisfies
\ref{oM1}--\ref{oM4}, \ref{oK1}, \ref{oK2} and \ref{oM5}. Then for each of the two orders of
the ends there are an anchor $\gamma_P$ of the end station at the first end and an anchor
$\gamma_Q$ of the end station at the second end such that $(\gamma_P,\gamma_Q)$ is a transfer
pair in the regular domain.
\end{ostat}

The proof is by contradiction and has four steps.

\emph{Step 1: the barrier} \FT{Section}{sec:barrier}. Suppose that
$(\gamma_P,\gamma_Q)$ is not a transfer pair: a point of the stable set of $\gamma_P$ has a
neighbourhood which contains no point of the stable set $W$ of $\gamma_Q$. Consider the set
of the points of the fold ring whose strong stable fibres lie in the closure of $W$, and let
$K$ be the support of the area measure on it. A backward inclination lemma shows that $K$ is
invariant under the step and closed under the branches of the scattering correspondence in
the backward direction. Together with the exit, $K$ separates a region adjacent to the exit
from the entrance, and the boundary of the region of the entrance is an invariant set. On a
half of the ring the twist has a strict sign \textup{(}\OvFull{\oref{thm:o-tuned}(2)}{\FTn{Theorem}{thm:ft-ring}(2)}\textup{)};
there the theorem of Birkhoff on the invariant sets of twist maps
\cite[Chapter~I]{Herman83} applies and shows that this boundary is a Lipschitz graph. The
result is \FTn{Theorem}{thm:br-barrier}: \emph{there are a closed invariant set $K$ and an
essential invariant circle\/ $\Gamma\subset K$, the \emph{barrier}, a Lipschitz graph with an
irrational rotation number which lies between the entrance and the exit, such that $S(y)\in K$
implies $y\in K$ for every regular branch $S$ of the scattering correspondence; and the
component\/ $\mathfrak V$ of the complement of $K$ which is adjacent to the entrance, the
\emph{allowed region}, contains closed curves which go around the annulus arbitrarily close
to\/ $\Gamma$.} In particular, a regular meeting whose future label lies on\/ $\Gamma$ has
its past label in $K$, and not in\/ $\mathfrak V$: a \emph{one-sided prohibition}
\textup{(}Figure~\ref{fig:o-fold}, right\textup{)}.

\emph{Step 2: the suspensions} \FT{Proposition}{prop:fx-suspension}. The part of the section
which contains the meetings is embedded, with its symplectic structure, into the cotangent
bundle $T^*\T^2$ of the torus of the weak angle and of the time. For an invariant circle\/
$\Gamma$ of the fold ring let $A_-(\Gamma)$ and $A_+(\Gamma)$ be the sets of the points of
the section whose past, respectively future, label lies on\/ $\Gamma$. They are tori, images
of bi-Lipschitz embeddings, Lagrangian in the Lipschitz sense, and they have \emph{the same
periods}: the integral of the Liouville form over a closed curve which winds $k$ times along
the angle and $n$ times along the time is $k\,c_\Gamma-n\,\aM_\Gamma$, with two numbers
$c_\Gamma$, $\aM_\Gamma$ which depend on the circle only. Hence one translation of the fibres
makes both tori exact.

\emph{Step 3: two exact tori cannot be disjoined piece by piece}
\FT{Theorem}{thm:tt-rigidity}. Let $L_-,L_+$ be closed exact Lagrangian submanifolds of
$T^*\T^2$ which lie near compact sets $A_-$, $A_+$, and let $A_-\cap A_+$ be covered by
finitely many open sets $V_\nu$ with pairwise disjoint neighbourhoods. Suppose that for
every $\nu$ a pair of Hamiltonian isotopies is given, one for each torus, which are small in
a quantitative sense determined by $A_\pm$ and the sets $V_\nu$. Then for at least one $\nu$
the moved tori still intersect in $V_\nu$. The moves with different $\nu$ are independent:
they need not be compatible with each other. This is derived, by means of generating
functions quadratic at infinity, from the theorem of Dimitroglou Rizell, Goodman and Ivrii
\cite[Theorem~B]{DGI16}: every closed exact Lagrangian submanifold of $T^*\T^2$ is
Hamiltonian isotopic to the zero section.

\emph{Step 4: the contradiction} \FT{Section}{sec:fold-passage}. The theorem of Step~3 is
applied to smooth approximations of the two suspensions of the barrier, on a finite covering
on which their intersection splits into finitely many pieces with disjoint neighbourhoods.
Near every piece the two tori are separated by two small moves. The past torus is moved
along an arc of labels in the allowed region, which exists by Step~1. After this move, by
the one-sided prohibition, no regular meeting remains; the meetings which remain are
singular, by \ref{oM5} they are of fold type, and they are removed by a small shift of the
future torus. This contradicts Step~3.

\osubsection{Condition \textup{(C2)}}\label{ss:o-C2}
A system of passages which is \emph{admissible for a route} with folds consists of an
admissible system of \oref{thm:o-route-chains} for each part of the route between two
consecutive folds, of the passages of the stations near the folds, and of one fold passage
for every fold \FT{Section}{ss:fo-exclusions}. By \oref{thm:o-route-chains}
and \oref{thm:o-transfer} the anchors of the first and of the last station of the route are
then joined by a chain, and \oref{thm:o-orbit} \OvFull{gives}{give}:

\begin{ostat}{theorem}{thm:o-C2}{one orbit}{}
Let $F\in\Sect(O,\bar a)$, $E\in M_F$ and $\varrho\in\{1,2\}$. If for some system of passages
which is admissible for the route\/ $\mathfrak r^\varrho$ the level\/ $\Lambda_{F,E}$ has no
violations, then there is an orbit of $H+F$ on this level which lies in the regular domain of
the route and passes from\/ $\T^n\times D_1$ to\/ $\T^n\times D_2$. In particular
$(F,E)\in\cT_L$.
\end{ostat}

\osection{Violations and exclusion charts}\label{sec:o-charts}

This section corresponds to Part~VIII\ofF, which proves condition \oC{3}. The
results of Sections~\ref{sec:o-mechanism} and~\ref{sec:o-folds} are conditional: the level
carries the required orbit if, for one of the two routes, the exclusion hypotheses hold for
some admissible system of passages. Here it is shown that the failure of these hypotheses on
\emph{both} routes confines the pair $(F,E)$ to the shadows of countably many exclusion
charts.

\osubsection{The result}\label{ss:o-vi-result}
Let\/ $\mathbf P$ be the set of the pairs $(F,E)$ with $F\in\Sect(O,\bar a)$ and $E\in M_F$.
A route is \emph{obstructed} on the level\/ $\Lambda_{F,E}$ if the level has violations for
every system of passages which is admissible for this route.

\begin{ostat}{theorem}{thm:o-vi}{exclusion}{}
There is a countable family $(Q_j)_{j\in\N}$ of exclusion charts, in the sense of
\oref{def:o-chart}, such that every pair $(F,E)\in\mathbf P$ for which both
routes are obstructed belongs to\/ $\bigcup_j\cZ(Q_j)$.
\end{ostat}

With \oref{thm:o-C2} this gives \OvFull{\eqref{eq:o-exclusion}}{\eqref{eq:exclusion}}: if\/ $(F,E)\in\mathbf P$ lies
in no shadow, one of the routes is not obstructed, and the level carries the orbit. The proof
has three ingredients, described in Sections~\ref{ss:o-route-charts}--\ref{ss:o-records}.

\osubsection{Route charts}\label{ss:o-route-charts}
The equations which describe a violation involve the perturbation only near one route, and
their rank is found by means of perturbations with small supports, which are not analytic.
Accordingly they are defined on a space of functions of finite smoothness. Let $Y$ be the
space of the real functions of class $C^b$, $b=20$, on\/ $\T^n\times\R^n$ with bounded
derivatives, and let\/ $\mathsf e:X\to Y$ be the multiplication by a fixed cut-off function
of the actions which is equal to one over a neighbourhood of both routes. A map\/
$\Phi(\hat F,x)$ is \emph{regular} if its composition with every smooth finite-dimensional
family $e\mapsto\hat F_e$ in $Y$ is of class $C^1$ in $(e,x)$; this gives first variations
with the properties required in \oQ{1}.

\begin{ostat}{definition}{def:o-rc}{}{}
A \emph{route chart of order $m$} for the route\/ $\mathfrak r^\varrho$ is a regular map\/
$\hat Q:\hat U\times B\times J\to\R^{m+1}$, where\/ $\hat U\subset Y$, $B\subset\R^m$,
$J\subset\R$ are open, with a finite list of \emph{probes} $\hat P_1,\dots,\hat P_\ell\in Y$,
such that:
\begin{enumerate}[label=\textup{(R\arabic*)},leftmargin=*]
\item\label{oR1} \emph{Locality.} $\hat Q(\hat F,x,E)$ depends on $\hat F$ only through its
restriction to the part\/ $\T^n\times\mathcal U^\varrho$ of the phase space over the
neighbourhood of the route, and the probes vanish outside a compact part of this set.
\item\label{oR2} \emph{Rank.} At every point the map
$(s,\xi)\mapsto\sum_\nu s_\nu\,\dvar\hat Q[\hat P_\nu]+D_x\hat Q\,\xi$ from\/
$\R^\ell\times\R^m$ to\/ $\R^{m+1}$ is surjective.
\end{enumerate}
Its \emph{shadow} is the set of the pairs $(F,E)\in X\times\R$ with\/ $\mathsf eF\in\hat U$,
$E\in J$ and\/ $\hat Q(\mathsf eF,x,E)=0$ for some $x\in B$.
\end{ostat}

\begin{ostat}{proposition}{prop:o-joint}{the joint chart}{}
Let\/ $\hat Q^1$, $\hat Q^2$ be route charts of the orders $m_1$, $m_2$ for the two routes.
Then the intersection of their shadows is contained in the union of the shadows of countably
many exclusion charts of the order $m_1+m_2$.
\end{ostat}

The proof is the formal expression of the count of Section~\OvFull{\ref{ss:o-three}}{\ref{ss:out-reduction}}. Put
$Q(F,x^1,x^2,E)=\bigl(\hat Q^1(\mathsf eF,x^1,E),\hat Q^2(\mathsf eF,x^2,E)\bigr)$: these are
$m_1+m_2+2$ equations in $m_1+m_2$ unknowns. The probes of the first route vanish over the
neighbourhood of the second one, so by \ref{oR1} they do not change\/ $\hat Q^2$, and
conversely; hence with respect to the probes of both routes the rank map of $Q$ is the direct
sum of the two maps of \ref{oR2}, and it is surjective. A function of $Y$ which vanishes
outside a compact set over the neighbourhoods of the routes is a limit in $Y$ of functions\/
$\mathsf eP$ with $P\in X$ \FT{Lemma}{lem:rc-dense}; surjectivity is an open condition, so
the probes can be replaced by analytic directions. After this replacement the directions act
on both groups of equations, but only the rank matters. Since $X$ is separable, countably
many such charts suffice.

\begin{ostat}{proposition}{prop:o-cover}{covering}{}
For $\varrho=1,2$ let\/ $\mathcal R^\varrho$ be a topological space with a countable base and\/
$\pr_\varrho:\mathcal R^\varrho\to X\times\R$ a map, not necessarily continuous. If every
point $v\in\mathcal R^\varrho$ has a neighbourhood $N_v$ such that\/ $\pr_\varrho(N_v)$ lies
in the shadow of a route chart for\/ $\mathfrak r^\varrho$, then\/
$\pr_1(\mathcal R^1)\cap\pr_2(\mathcal R^2)$ lies in the union of the shadows of countably
many exclusion charts.
\end{ostat}

Thus \oref{thm:o-vi} is reduced to two tasks for one route: to construct a route
chart near every violation, and to organize the violations into a space with a countable
base in which the chart of one violation vanishes on a whole neighbourhood.

\osubsection{Configurations, frozen charts and probes}\label{ss:o-probes}
Every failure of an exclusion hypothesis is reduced to the existence of a
\emph{configuration} of one of ten types: a finite collection of points of the level, of
tangent lines and of integers which satisfies $m+1$ equations, where $m$ is the number of its
free coordinates \FT{Section}{ss:vi-plan}.
\begin{center}\small
\begin{tabular}{@{}lll@{}}
\hline
Type & Configuration & Hypothesis\\
\hline
P1 & a cycle with a multiplier which is a root of unity & \ref{oPe1}\\
P2 & two cycles with commensurable actions & \ref{oPe2}\\
P3 & a heteroclinic point which is not transverse & \ref{oPe3}\\
M1 & a common line of the kernels of the two labels at a meeting & \ref{oM1}\\
J & a critical zero of the density\/ $\mathsf j$ of the labels & \ref{oM2}, \ref{oM5}\\
I$_\pm$ & a degenerate loss of immersivity of a label on the singular curve & \ref{oM3}\\
T$_\pm$ & a tangency of the images of two singular points & \ref{oM4}\\
E & a finite graph of positions with an excess of edges & \ref{oK1}, \ref{oK2}\\
C & a simple cycle of positions with a multiplier which is a root of unity & \ref{oK1}\\
R & an infinite repetition of a word & \ref{oK2}\\
\hline
\end{tabular}
\end{center}
If no configuration of these types exists, the hypotheses hold
\FTs{Lemmas~\fnum{lem:pv-reduction}, \fnum{lem:sl-reduction}, \fnum{lem:wo-reduction}}. For
every type a route chart is constructed near a given configuration
\FTs{Sections~\fnum{sec:periodic}--\fnum{sec:words-charts}}. Two tools are used.

\emph{Frozen charts} \FT{Section}{sec:probes}. The equations must be defined for all the
perturbations close to a given one, and they must be regular. The coordinate changes of
Parts~III, VI and~VII do not have this property: they depend on the perturbation through
finitely many of its Fourier coefficients and through its norms. Therefore the coordinate
map of a chart of the given system, its \emph{frame}, is kept, and only the level function is
recomputed for the nearby perturbations; the invariant manifolds, their coordinates and their
fibres are then recomputed by the same construction. The objects obtained depend regularly on
the perturbation, and only through its values near a compact part of the route.

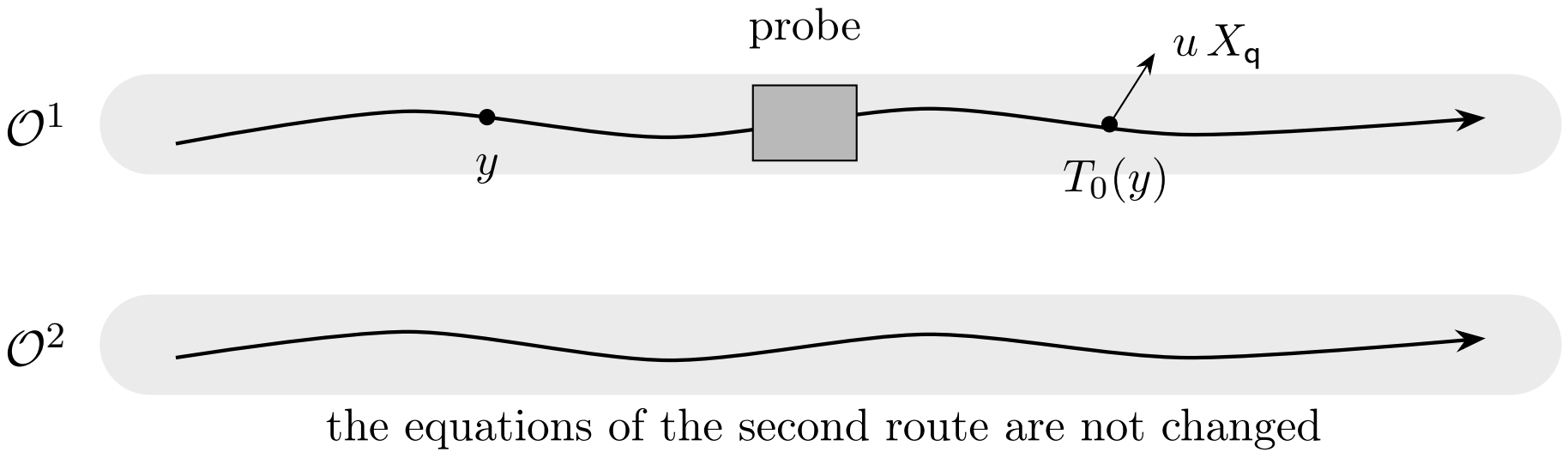
\begin{figure}[t]
\centering
\begin{tikzpicture}[>=Stealth,scale=1.0]
 \draw[line width=22pt,gray!16,line cap=round] (0,1.5)--(10.5,1.5);
 \draw[line width=22pt,gray!16,line cap=round] (0,-0.2)--(10.5,-0.2);
 \node[left] at (-0.5,1.5) {$\Reg^1$};
 \node[left] at (-0.5,-0.2) {$\Reg^2$};
 \draw[thick,->] plot[smooth] coordinates {(0.2,1.35) (2,1.6) (4,1.4) (6,1.62) (8,1.42) (10.3,1.55)};
 \draw[thick,->] plot[smooth] coordinates {(0.2,-0.3) (2,-0.1) (4,-0.32) (6,-0.12) (8,-0.3) (10.3,-0.15)};
 \draw[fill=gray!55,draw=black] (4.65,1.22) rectangle (5.45,1.8);
 \node[above] at (5.05,1.95) {\small probe};
 \fill (2.6,1.555) circle (1.8pt);
 \fill (7.4,1.5) circle (1.8pt);
 \node[below] at (2.6,1.4) {\small $y$};
 \node[below] at (7.45,1.38) {\small $T_0(y)$};
 \draw[->] (7.4,1.5)--(7.75,2.05);
 \node[right] at (7.75,2.1) {\small $u\,X_{\mathsf q}$};
 \node at (5.2,-0.85) {\small the equations of the second route are not changed};
\end{tikzpicture}
\caption{A probe is supported in a small box on an orbit of a configuration, over the
neighbourhood of one route. To the first order it changes the transition map through the box
by a prescribed Hamiltonian field, and it does not enter the equations of the other
route.}\label{fig:o-probe}
\end{figure}

\emph{Probes} \FT{Lemma}{lem:pb-box}. Let an arc of an orbit of the reduced system be given,
and a function\/ $\mathsf q$ near its end point. There is a perturbation\/ $\hat P_{\mathsf q}$
of class $C^b$, supported in an arbitrarily small box around an interior point of the arc,
such that along the family\/ $\hat F_u=\mathsf eF_0+u\hat P_{\mathsf q}+\dots$ the level
function changes only in the box, and the transition map $T_u$ along the arc satisfies
\[
 \frac{\partial}{\partial u}\,T_u\Big|_{u=0}=X_{\mathsf q}\circ T_0 ,
\]
where $X_{\mathsf q}$ is the Hamiltonian vector field of\/ $\mathsf q$. Thus a probe changes
the passage of the orbits through the box by a prescribed Hamiltonian field, to the first
order, and changes nothing else in the equations \textup{(}Figure~\ref{fig:o-probe}\textup{)}.
With such probes, placed on the orbits of a
configuration away from the invariant manifolds whose charts must not change, the rank
\ref{oR2} is computed for each of the ten types; for the types which concern the passages
this requires two properties of the sections, which are added to the definition of an
admissible system \FT{Section}{ss:vi-sections}.

\osubsection{Records and the covering}\label{ss:o-records}
A route chart which is constructed near a configuration of a pair $(F_0,E_0)$ vanishes at the
configurations of the same type of the \emph{frozen} objects of this pair. A violation at a
nearby pair $(F,E)$ is a configuration of the objects which Sections~\ref{sec:o-mechanism}
and~\ref{sec:o-folds} construct for $(F,E)$ itself: its invariant circles, rings and anchors;
and these do not depend continuously on the pair. The difficulty is resolved as follows
\FT{Section}{sec:covering}. A violation is recorded together with the objects which certify
it: the points of the configuration, the invariant sets on which its labels lie, the orbits
which are asymptotic to them, and finitely many integers. The \emph{records} of one route
form a space with a countable base, a subspace of a countable union of products of separable
metric spaces. A record of a nearby pair which is close to a given record is a configuration
of the frozen objects of the given pair, by two uniqueness properties of the frozen charts
\FTs{Lemmas~\fnum{lem:pb-ring}, \fnum{lem:pb-fibre}}: \emph{an invariant set which lies in
the tube of a frozen chart lies on its invariant manifold}, and \emph{an orbit which
approaches an orbit of the manifold fast enough lies on its strong fibre}. Hence the route
chart of a record vanishes on a neighbourhood of the record, and
\oref{prop:o-cover} gives \oref{thm:o-vi}.

Nothing is assumed about the dependence of the sets $M_F$, of the invariant circles and of
the violations on the pair $(F,E)$; the set\/ $\mathbf P$ need not be measurable, and the
shadows of the charts are not open sets. The argument uses only that the violations can be
described by countably many systems of equations of full rank.

\osection{\OvFull{The assembly, the logical structure and the state of the verification}{The
assembly and the logical structure}}\label{sec:o-assembly}

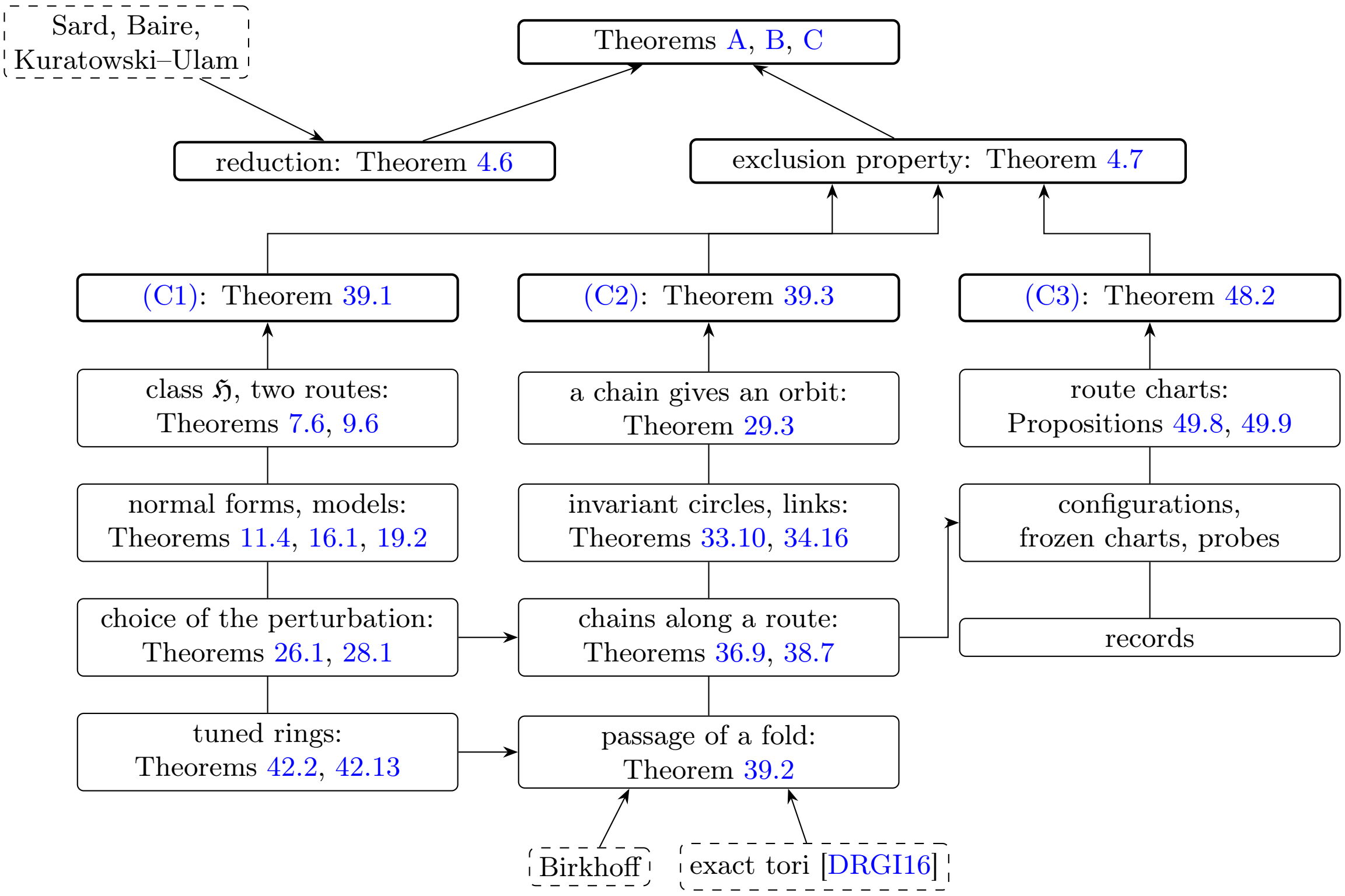
\begin{figure}[t]
\centering
\begin{tikzpicture}[>=Stealth,
  box/.style={draw,rounded corners=2pt,align=center,font=\footnotesize,inner sep=3pt,
              text width=4.1cm},
  head/.style={draw,thick,rounded corners=2pt,align=center,font=\footnotesize,inner sep=3pt,
              text width=4.1cm},
  ext/.style={draw,dashed,rounded corners=2pt,align=center,font=\footnotesize,inner sep=3pt}]
 \node[head] (ABC) at (0,0) {Theorems \OvFull{\ref{thm:o-A}, \ref{thm:o-B}, \ref{thm:o-C}}{\ref{thm:A}, \ref{thm:B},
   \ref{thm:C}}};
 \node[head] (red) at (-3.9,-1.35) {reduction: \oref{thm:o-reduction}};
 \node[head,text width=5.4cm] (ver) at (2.6,-1.35)
   {exclusion property: \oref{thm:o-verification}};
 \node[ext] (sard) at (-6.6,0) {Sard, Baire,\\ Kuratowski--Ulam};
 \node[head] (C1) at (-5.0,-2.9) {\oC{1}: \OvFull{\oref{thm:o-energy}}{\FTn{Theorem}{thm:fo-C1}}};
 \node[head] (C2) at (0,-2.9) {\oC{2}: \oref{thm:o-C2}};
 \node[head] (C3) at (5.0,-2.9) {\oC{3}: \oref{thm:o-vi}};
 \node[box] (a1) at (-5.0,-4.15) {class\/ $\fH$, two routes:\\
   Theorems~\OvFull{\ref{thm:o-class}, \ref{thm:o-routes}}{\fnum{thm:class}, \fnum{thm:routes}}};
 \node[box] (a2) at (-5.0,-5.45) {normal forms, models:\\
   Theorems~\OvFull{\ref{thm:o-hyp}, \ref{thm:o-models}}{\fnum{thm:hyp}, \fnum{thm:active},
   \fnum{thm:wall}}};
 \node[box] (a3) at (-5.0,-6.75) {choice of the perturbation:\\
   \OvFull{\oref{thm:o-prep}}{Theorems~\fnum{thm:prep-three}, \fnum{thm:prep-higher}}};
 \node[box] (a4) at (-5.0,-8.05) {tuned rings:\\
   \OvFull{\oref{thm:o-tuned}}{Theorems~\fnum{thm:ft-circle}, \fnum{thm:ft-ring}}};
 \node[box] (b1) at (0,-4.15) {a chain gives an orbit:\\
   \OvFull{\oref{thm:o-orbit}}{\FTn{Theorem}{thm:dyn-orbit}}};
 \node[box] (b2) at (0,-5.45) {invariant circles, links:\\
   Theorems~\OvFull{\ref{thm:o-kam}, \ref{thm:o-links}}{\fnum{thm:ring-kam}, \fnum{thm:ps-links}}};
 \node[box] (b3) at (0,-6.75) {chains along a route:\\
   Theorems~\OvFull{\ref{thm:o-edges}, \ref{thm:o-route-chains}}{\fnum{thm:edges-chain},
   \fnum{thm:nodes-chains}}};
 \node[box] (b4) at (0,-8.05) {passage of a fold:\\
   \OvFull{\oref{thm:o-transfer}}{\FTn{Theorem}{thm:fo-transfer}}};
 \node[ext] (birk) at (-1.35,-9.35) {Birkhoff};
 \node[ext] (dgi) at (1.2,-9.35) {exact tori \cite{DGI16}};
 \node[box] (c1) at (5.0,-4.15) {route charts:\\
   Propositions~\OvFull{\ref{prop:o-joint}, \ref{prop:o-cover}}{\fnum{prop:rc-joint},
   \fnum{prop:rc-cover}}};
 \node[box] (c2) at (5.0,-5.45) {configurations,\\ frozen charts, probes};
 \node[box] (c3) at (5.0,-6.75) {records};
 \draw[->] (red) -- (ABC);
 \draw[->] (ver) -- (ABC);
 \draw[->] (sard) -- (red);
 \draw[->] (C1.north) -- ++(0,0.45) -| ([xshift=-12mm]ver.south);
 \draw[->] (C2.north) -- ++(0,0.45) -| (ver.south);
 \draw[->] (C3.north) -- ++(0,0.45) -| ([xshift=12mm]ver.south);
 \draw[->] (a1) -- (C1);
 \draw (a2) -- (a1);
 \draw (a3) -- (a2);
 \draw (a4) -- (a3);
 \draw[->] (b1) -- (C2);
 \draw (b2) -- (b1);
 \draw (b3) -- (b2);
 \draw (b4) -- (b3);
 \draw[->] (birk) -- ([xshift=-9mm]b4.south);
 \draw[->] (dgi) -- ([xshift=9mm]b4.south);
 \draw[->] (c1) -- (C3);
 \draw (c2) -- (c1);
 \draw (c3) -- (c2);
 \draw[->] (a3.east) -- (b3.west);
 \draw[->] (a4.east) -- (b4.west);
 \draw[->] (b3.east) -- ++(0.55,0) |- (c2.west);
\end{tikzpicture}
\caption{The structure of the proof. An arrow means ``is used in''. The boxes of a column,
listed in the order of the paper and joined by lines, are all used in the statement at the
head of the column. Only the principal dependences are shown; the dashed boxes are the
principal results taken from the literature.}\label{fig:o-structure}
\end{figure}

This section corresponds to Part~IX\ofF. It assembles the results of the preceding sections
into the proof of the exclusion property, gives the order in which the objects of the proof
are chosen, and describes the dependence of the main statements on each other
\textup{(}Figure~\ref{fig:o-structure}\textup{)}\OvFull{; it
ends with remarks on how the proof can be checked and on the state of its verification}{}.

\osubsection{The proof of the exclusion property}\label{ss:o-final}
The results of Sections~\ref{sec:o-geometry}--\ref{sec:o-charts} are assembled in
\FTn{Section}{sec:final}. Let $H\in\fH$, $\sigma>0$, $L=(D_1,D_2)\in\cL(H)$, and let
$O'\subset\Sph(\cA_\sigma)$ be open and nonempty.
\begin{enumerate}[label=\textup{(\arabic*)},leftmargin=*]
\item \emph{The geometry.} A reference energy $E_*$ is fixed
\textup{(}Section~\ref{ss:o-reference}\textup{)}.
\item \emph{The perturbation.} \oref{thm:o-prep} \OvFull{gives}{give} the function $B_*$ with the
direction in $O'$, the two routes, and the sector\/ $\Sect(O,\bar a)$ with the interval\/
$\cI$; the choices are made so that all the conditions of Section~\ref{ss:o-order} hold.
\item \emph{The energies.} \oref{thm:o-energy} \OvFull{gives}{give} the compact sets $M_F\subset\cI$
of measure greater than $\frac34|\cI|$: condition \oC{1}.
\item \emph{One orbit.} If one of the routes has an admissible system of passages without
violations, \oref{thm:o-C2} gives $(F,E)\in\cT_L$: condition \oC{2}.
\item \emph{The charts.} Otherwise both routes are obstructed, and by \oref{thm:o-vi}
the pair $(F,E)$ lies in the shadow of an exclusion chart: condition \oC{3}.
\end{enumerate}
This is the exclusion property of the triple $(H,\sigma,L)$
\FT{Proposition}{prop:fin-exclusion}. Since\/ $\fH$ is open and dense
\textup{(}\oref{thm:o-class}\textup{)} and its elements are Morse with distinct
critical values, \oref{thm:o-verification} follows, and
\oref{thm:o-reduction} gives Theorems~\OvFull{\ref{thm:o-A}, \ref{thm:o-B}
and~\ref{thm:o-C}}{\ref{thm:A}, \ref{thm:B} and~\ref{thm:C}}.

\osubsection{The order of the choices}\label{ss:o-order}
The objects of the proof are chosen in the following order. An object may depend only on the
objects which are named before it.
{\small
\begin{longtable}{@{}p{1.75cm}p{0.80\textwidth}@{}}
\hline
In advance & The orders of smoothness: $k_{\mathrm K}$, $k_{\mathrm F}$ of the theorems on
invariant circles and $k_0=\max(k_{\mathrm K},k_{\mathrm F})+40$ of the real norms.\\
Data & The domain $D$ and its complex neighbourhood; the class\/ $\fH$; $H\in\fH$; the
numbers $\sigma$, $R$; an admissible pair $L$; a reference energy $E_*$.\\
(S1) & An open set of directions; the old part $V_0$ in it, and the old walls; for $n\ge4$
the tolerances of the wall models. \emph{The two routes.} The neighbourhoods of the folds,
the lower bound $b_0$ for the twist outside them, the Diophantine constant $q$.\\
(S2) & The design part of the perturbation along the routes. For $n=3$: the cancellation
polynomials; the strengths, row by row in the order of decreasing seniority, each followed
by the constants of the stations of its row. For $n\ge4$: the models of the free turns
\textup{(}strength, cut, correction\textup{)}; then the smooth new part $V_1$. The strips of
the folds.\\
(S3) & The corrections. For $n=3$: the cuts and the corrections of the models. For $n\ge4$:
the accuracy $\xi$, the analytic new part $V_2$, the relative strength $\vartheta$, the cuts
and the corrections of the old walls. This gives $B_*$. Then the constants of the tuned
rings.\\
(S4) & The sector: the neighbourhood $O$ of the direction of $B_*$, the interval\/ $\cI$, the
bound $\bar a$ of the amplitude, in this order.\\
Then & For every $F$ of the sector the set $M_F$; the exclusion charts of the sector; the
residual set\/ $\cG$ of the families, for all the admissible pairs, sectors and charts.\\
Last & The points $p_1,p_2$ and their neighbourhoods; the threshold $\eps_0$; the parameter
$\eps$; the energy $E\in M_{\eps G(\eps)}$ outside the shadows; an admissible system of
passages, the chain and the orbit.\\
\hline
\end{longtable}}

The theorems of Sections~\ref{sec:o-mechanism}--\ref{sec:o-charts} impose conditions on
these choices: fifteen groups of conditions, \oO{1}--\oO{15}\OvFull{ in \cite{Full}}{},
each of the form ``a parameter of a stage is small, or large, after the objects which precede
it''. The typical danger is a cycle: a threshold which is needed before a parameter is
chosen but which depends on it. For instance, the lower bound for the twist of the stations
must be known before the strengths, while the twist tends to zero at a fold; therefore the
neighbourhoods of the folds are fixed in the stage (S1), and inside them a second, smaller
bound is used, which is fixed with the strips of the folds. That all the conditions can be
satisfied simultaneously is the content of \FTn{Proposition}{prop:fin-order}, in which the
objects and the conditions are listed stage by stage and it is checked that no condition
involves an object which is chosen later. A more detailed table of the order of the
choices precedes the list of the stages in \FTn{Section}{ss:fin-order}.

\osubsection{The structure of the proof}\label{ss:o-structure}
Figure~\ref{fig:o-structure} shows the dependence of the main statements. The table gives the
size of the parts\ofF\ and the nature of their arguments.
{\small
\begin{longtable}{@{}p{0.8cm}p{1.45cm}p{0.33\textwidth}p{0.36\textwidth}@{}}
\hline
Part & Pages & Content & Nature of the argument\\
\hline
\endhead
I & \opages{part:statement}{part:geometry} & introduction, outline; results, exclusion
property, reduction & Baire category and the theorem of
Sard; self-contained\\
II & \opages{part:geometry}{part:reduction} & frequency map, class\/ $\fH$, routes & differential topology and arithmetic of
the integrable part; self-contained\\
III & \opages{part:reduction}{part:models} & normal forms; invariant graphs and fibres & explicit changes of variables;
the theorems on invariant graphs are proved in the form needed\\
IV & \opages{part:models}{part:prep} & the two models of the nodes & analysis of two explicit Hamiltonian systems,
independent of the rest\\
V & \opages{part:prep}{part:dynamics} & choice of the perturbation & combines II--IV\\
VI & \opages{part:dynamics}{part:folds} & twist maps, chains, passages, edges, nodes & variational theory of twist maps,
proved in the form needed; shadowing; the passage through a loop\\
VII & \opages{part:folds}{part:violations} & invariant circles; folds & theorems on invariant circles, with proofs; the
barrier; exact Lagrangian tori\\
VIII & \opages{part:violations}{part:final} & violations, exclusion charts & transversality in a space of finite
smoothness; covering argument\\
IX & \opages{part:final}{app:sard} & assembly; the order of the choices & bookkeeping\\
\hline
\end{longtable}}

Part~II concerns the integrable part only. Part~III uses the clock charts and the
description of the edges of Part~II. Part~IV studies the models by themselves, with the
theorems on invariant manifolds of Part~III. Part~V combines Parts~II--IV. Part~VI uses
Parts~II--V, and its twist bound is defined in condition \oO{7} of Part~VII. Part~VII
uses Parts~II, III, V and~VI, and it proves the theorem on invariant circles which is
stated and used in Part~VI. The radii and the constants of the twist charts of Parts~VI
and~VII are fixed in conditions \oO{12}, \oO{13} of Part~VIII. Part~VIII uses Parts~II,
III and~V--VII. The exclusion charts of Part~I are used only in Parts~VIII and~IX.

\medskip
\emph{Results taken from the literature.} The complete list, with the places where each
result is used, is in \FTn{Section}{ss:fin-structure}. The principal ones are: the theorem
of Sard \cite{Sard42} and the existence of Whitney stratifications of semialgebraic sets, in
Parts~I, II and~V; the theorems of Baire and of Kuratowski and Ulam \cite{Kechris95}; the
theorem of Birkhoff on the invariant sets of twist maps of the annulus
\cite[Chapter~I]{Herman83}, in the form of \cite[Theorem~5]{Labrousse12}; the theorem of
Dimitroglou Rizell, Goodman and Ivrii \cite[Theorem~B]{DGI16}; the stable manifold theorem
with the continuous dependence of the local invariant manifolds on the system
\cite{HPS77}; and the theorem of Poincar\'e on the homeomorphisms of the circle. No theorem
on the persistence of invariant circles or tori and no theorem on normally hyperbolic
invariant manifolds is quoted: the statements which are used are proved \OvFull{in \cite{Full}}{in this paper} in
the form in which they are needed, and so are the facts of the theory of Aubry and Mather,
apart from the theorems of Birkhoff and of Poincar\'e.

\subsection{Principal notation}\label{ss:out-notation}
The table lists the notation which is used throughout the paper, with the places where it
is introduced. The letters $H$ and $H_0$ both denote the integrable part: $H_0$ in Part~I,
where the perturbation is written as $\eps G$, and $H$ in Parts~II--VIII. In Part~IX the
letter $H$ is used where the results of Parts~II--VIII are assembled, and $H_0$ where
those of Part~I are applied.
{\small
\begin{longtable}{@{}p{0.215\textwidth}p{0.5\textwidth}p{0.21\textwidth}@{}}
\hline
$D$, $\Xz$, $\cA_\sigma$, $\fF_{\sigma,R}$ & domain of actions; spaces of integrable
parts, of perturbations, of families & Section~\ref{ss:spaces}\\
$\cL(H_0)$, $\cT_L$ & admissible pairs; transfer set & Section~\ref{ss:admissible}\\
$\Sect(O,\bar a)$, $Q$, $\cZ(Q)$ & sector; exclusion chart and its shadow &
Section~\ref{ss:charts}\\
$g$, $m$, $l$, $\Lambda_E$, $\gamma$ & gradient of $H$; $n-1$; $n-2$; level; frequency
direction & Section~\ref{sec:frequency}\\
$M$, $h$ & clock chart; level function of $H$ & Section~\ref{sec:frequency}\\
$\Pi$, $\Gamma_\Pi$, $(I,J)$, $\Omega$ & rational plane, its resonance module, strong and
weak actions, weak frequency & Definition~\ref{def:edge}\\
$\fH$, $E_*$, $\mathfrak r^\varrho$, $U^\varrho$ & class of integrable parts; reference
energy; routes; the open sets which contain them &
Sections~\ref{sec:class}--\ref{sec:routes}\\
$(x,t,z)$, $h_F$ & coordinates of a clock chart; level function of $H+F$ &
Section~\ref{ss:level-function}\\
$\Lambda_{F,E}$, $\mathcal U^\varrho$, $\Reg^\varrho$, $\lambda$ & level of $H+F$;
neighbourhood of a route and regular domain; action form & Section~\ref{ss:dyn-level}\\
$\cI$ & interval of energies & Theorems~\ref{thm:prep-three}, \ref{thm:prep-higher}\\
$M_F$ & tuned energies & Theorem~\ref{thm:fo-C1}\\
$(\mathbb V,\vartheta,d,\Xi)$, $\mathcal K$ & reduced chart, its Hamiltonian &
Definition~\ref{def:ring-reduced}\\
$\imath$, $\mathsf P$, $\mathsf h$, $\mathsf W^{s,u}$ & twist chart: graph, interval of
momenta, twist function, fibres & Definition~\ref{def:ring-twist}\\
$f$ & the step: the map of the time $d$ on the graph & Section~\ref{ss:ring-step}\\
$\fA$, $\mathfrak o_{m/q}$ & ring; anchor & Sections~\ref{sec:ring}, \ref{sec:twist}\\
$W^{s,u}_{\Reg}(\gamma)$, $\mathcal A(\gamma)$ & invariant manifolds and action of a
cycle & Section~\ref{ss:dyn-chains}\\
$\mathcal S$, $\mathcal W^\pm$, $\fM$, $\pi_\pm$, $S$ & section, traces, meeting set,
labels, branch of the correspondence & Sections~\ref{sec:passage}, \ref{ss:wd-meetings}\\
$Y$, $\mathsf e$, $\hat Q$ & space of functions of class $C^b$; extension operator; route
chart & Section~\ref{sec:route-charts}\\
$\Psi$, $\Xi_{\hat F,E}$, $\mathcal K_{\hat F,E}$ & frame; frozen chart and its
Hamiltonian & Section~\ref{ss:pb-frames}\\
\hline
\end{longtable}}

\section{Setting and main results}\label{sec:setting}

\subsection{Phase space}\label{ss:phase}
Throughout the paper $n\ge 3$ is an integer, $\T=\R/\Z$, and $D\subset\R^n$ is a bounded open
set, the \emph{domain of actions}. The phase space is $\T^n\times D$ with coordinates
$(\theta,p)$ and symplectic form $\sum_i dp_i\wedge d\theta_i$. The Hamiltonian system defined by
a function $H$ on $\T^n\times D$ is
\[
 \dot\theta=\partial_pH(\theta,p),\qquad \dot p=-\partial_\theta H(\theta,p).
\]
All Hamiltonians in this paper are autonomous, so $H$ is constant along every solution.
The set $\T^n\times\{p\}$, $p\in D$, is called the \emph{unperturbed torus} over $p$; it is
invariant under the system defined by any function of $p$ alone.

Angles have period one. In terms of the angles $q=2\pi\theta$ of period $2\pi$ and the form
$\sum_i dp_i\wedge dq_i$, the same function $H$ defines a system whose solutions are the same
curves traversed $2\pi$ times slower, and a strip $|\im\theta_i|\le\sigma$ becomes the strip
$|\im q_i|\le2\pi\sigma$. All statements below are insensitive to this change.

\subsection{Spaces of analytic functions}\label{ss:spaces}
We fix once and for all a bounded open set $\DC\subset\C^n$ containing the closure
$\overline D$ of $D$, and we put
\[
 d_0=\dist\bigl(\overline D,\C^n\setminus\DC\bigr)>0 .
\]
Distances in $\C^n$ are Euclidean. For $\sigma>0$ let
\[
 \Ks=\bigl\{(\theta,p)\in(\C/\Z)^n\times\C^n:\ |\im\theta_i|\le\sigma\ (1\le i\le n),\
 \dist(p,\overline D)\le\sigma\bigr\},
\]
and for $R>0$ let $\Disc_R=\{z\in\C:\ |z|\le R\}$ and $\mathbb D_R=\{|z|<R\}$. A point of
$\overline{\DC}$, of $\Ks$ or of $\Ks\times\Disc_R$ is called \emph{real} if all its coordinates
are real.

\begin{definition}\label{def:spaces}
\begin{enumerate}[label=\textup{(\alph*)},leftmargin=*]
\item $\Xz$ is the space of continuous functions $\overline{\DC}\to\C$ which are holomorphic in
$\DC$ and real at real points.
\item $\cA_\sigma$ is the space of continuous functions $\Ks\to\C$ which are holomorphic in the
interior of $\Ks$ and real at real points.
\item $\fF_{\sigma,R}$ is the space of continuous functions $\Ks\times\Disc_R\to\C$ which are
holomorphic in the interior of $\Ks\times\Disc_R$ and real at real points.
\end{enumerate}
Each space is equipped with the supremum norm, denoted by $\|\cdot\|$. The unit sphere of
$\cA_\sigma$ is denoted by $\Sph(\cA_\sigma)$.
\end{definition}

Elements of $\Xz$ are the \emph{integrable parts} $H_0(p)$, elements of $\cA_\sigma$ are the
\emph{perturbations} $F(\theta,p)$, and elements of $\fF_{\sigma,R}$ are the \emph{families of
perturbations} $G(\theta,p,z)$. For $G\in\fF_{\sigma,R}$ and $z\in\Disc_R$ we write
$G(z)=G(\cdot,\cdot,z)$. We identify $\cA_\sigma$ with the closed subspace of
$\fF_{\sigma,R}$ formed by the functions which do not depend on $z$; this identification is
isometric.

\begin{lemma}\label{lem:spaces}
\begin{enumerate}[label=\textup{(\alph*)},leftmargin=*]
\item $\Xz$, $\cA_\sigma$ and $\fF_{\sigma,R}$ are separable real Banach spaces.
\item $\Ks$ is the closure of its interior.
\item \textup{(Cauchy estimates.)} For $H\in\Xz$, $p\in\overline D$ and every multi-index
$\alpha$,
\[
 |\partial^\alpha H(p)|\le\alpha!\,\bigl(\sqrt n/d_0\bigr)^{|\alpha|}\,\|H\| .
\]
For $F\in\cA_\sigma$, every real point $(\theta,p)$ with $p\in\overline D$ and every
multi-index $\alpha$,
\[
 |\partial^\alpha F(\theta,p)|\le\alpha!\,\bigl(\sqrt n/\sigma\bigr)^{|\alpha|}\,\|F\| .
\]
\item Let $G\in\fF_{\sigma,R}$. For every $(\theta,p)\in\Ks$ the function $G(\theta,p,\cdot)$ is
holomorphic in $\mathbb D_R$. For every integer $k\ge0$ the derivative $\partial_z^kG$ is
continuous on $\Ks\times\mathbb D_R$, holomorphic in the interior, real at real points, and
\begin{equation}\label{eq:cauchy-z}
 \sup_{(\theta,p)\in\Ks}\bigl|\partial_z^kG(\theta,p,z)\bigr|\le\frac{k!\,R\,\|G\|}{(R-|z|)^{k+1}}
 \qquad(|z|<R).
\end{equation}
In particular, for real $r\in(-R,R)$ the functions $G(r)$ and $G'(r)=\partial_zG(\cdot,\cdot,r)$
belong to $\cA_\sigma$, the maps
\[
 (G,r)\longmapsto G(r),\qquad (G,r)\longmapsto G'(r),\qquad
 \fF_{\sigma,R}\times(-R,R)\longrightarrow\cA_\sigma ,
\]
are continuous, and for fixed $G$ the curve $r\mapsto G(r)$ is continuously differentiable in
the norm of $\cA_\sigma$, with derivative $G'(r)$.
\end{enumerate}
\end{lemma}

\begin{proof}
(a) Each of the three spaces is a real-linear subspace of the space of complex-valued continuous
functions on a compact metric space, which is separable in the supremum norm. A uniform limit of
holomorphic functions is holomorphic and a uniform limit of functions which are real at real
points has the same property, so the subspace is closed.

(b) Let $(\theta,p)\in\Ks$ and choose $p_0\in\overline D$ with $|p-p_0|=\dist(p,\overline D)$.
For $t\in(0,1]$ put $\theta_t=\re\theta+i(1-t)\im\theta$ and $p_t=p+t(p_0-p)$. Then
$|\im\theta_{t,i}|<\sigma$ and $\dist(p_t,\overline D)\le(1-t)|p-p_0|<\sigma$, so
$(\theta_t,p_t)$ belongs to the open set
$\{|\im\theta_i|<\sigma,\ \dist(p,\overline D)<\sigma\}\subset\Int\Ks$, and
$(\theta_t,p_t)\to(\theta,p)$ as $t\to0$.

(c) Let $(\theta,p)$ be a real point with $p\in\overline D$. If
$|\theta'_i-\theta_i|<\sigma/\sqrt n$ and $|p'_i-p_i|<\sigma/\sqrt n$ for all $i$, then
$|\im\theta'_i|<\sigma$ and $\dist(p',\overline D)\le|p'-p|<\sigma$. Hence the open polydisc of
polyradius $\sigma/\sqrt n$ centred at $(\theta,p)$ lies in the interior of $\Ks$, and the second
estimate is Cauchy's inequality on this polydisc. The first estimate is obtained in the same way from the polydisc of polyradius
$d_0/\sqrt n$ centred at $p$, which lies in $\DC$.

(d) The interior of $\Ks\times\Disc_R$ contains $\Int\Ks\times\mathbb D_R$, so
$G(\theta,p,\cdot)$ is holomorphic in $\mathbb D_R$ when $(\theta,p)\in\Int\Ks$. By (b) an
arbitrary point $(\theta,p)\in\Ks$ is a limit of points $(\theta_j,p_j)\in\Int\Ks$, and
$G(\theta_j,p_j,\cdot)\to G(\theta,p,\cdot)$ uniformly on $\Disc_R$ because $G$ is uniformly
continuous. Therefore $G(\theta,p,\cdot)$ is holomorphic in $\mathbb D_R$ and continuous on
$\Disc_R$ for every $(\theta,p)\in\Ks$, and Cauchy's formula gives
\[
 \partial_z^kG(\theta,p,z)=\frac{k!}{2\pi i}\oint_{|\zeta|=R}
 \frac{G(\theta,p,\zeta)}{(\zeta-z)^{k+1}}\,d\zeta\qquad\bigl((\theta,p)\in\Ks,\ |z|<R\bigr).
\]
The right-hand side is continuous in $(\theta,p,z)$, holomorphic in $(\theta,p)\in\Int\Ks$ and in
$z$, and bounded as in \eqref{eq:cauchy-z}. It is real at real points, being a limit of difference
quotients which are real there. Consequently $G(r),G'(r)\in\cA_\sigma$ for real $r\in(-R,R)$,
and Taylor's formula in $z$ with the bound \eqref{eq:cauchy-z} for $k=2$ yields, for
$|r|,|r+h|\le\rho<R$,
\[
 \|G(r+h)-G(r)-hG'(r)\|\le\frac{R\,\|G\|}{(R-\rho)^3}\,h^2 .
\]
This shows that $r\mapsto G(r)$ is differentiable in norm with derivative $G'(r)$. The maps
$G\mapsto G(r)$ and $G\mapsto G'(r)$ are linear and bounded uniformly for $|r|\le\rho$, and
$r\mapsto G(r)$, $r\mapsto G'(r)$ are Lipschitz on $[-\rho,\rho]$ by \eqref{eq:cauchy-z} with
$k=1,2$; the joint continuity follows.
\end{proof}

\subsection{Genericity, tails and slices}\label{ss:slices}
A subset of a topological space is \emph{residual} if it contains a countable intersection of
open dense sets. All spaces in which we use this notion are complete metric spaces or open
subsets of such spaces, so residual sets are dense by the Baire category theorem, and a
countable intersection of dense $G_\delta$ sets is a dense $G_\delta$ set.

An element $A\in\fF_{\sigma,R}$ with $A(0)=0$ is called a \emph{tail}. For a tail $A$ the closed
affine subspace
\[
 A+\cA_\sigma=\{G\in\fF_{\sigma,R}:\ G-G(0)=A\}
\]
is called the \emph{slice} of $A$. Thus a slice consists of the families with prescribed
dependence on the parameter, the term $G(0)$ being free. Every $G\in\fF_{\sigma,R}$ lies in
exactly one slice, that of the tail $G-G(0)$, and the map $F\mapsto A+F$ is an isometry of
$\cA_\sigma$ onto the slice.

\subsection{Main results}\label{ss:main}
For $H_0\in\Xz$ and $G\in\fF_{\sigma,R}$ we consider the Hamiltonians
\[
 H_\eps(\theta,p)=H_0(p)+\eps\,G(\theta,p,\eps),\qquad \eps\in(-R,R),
\]
on $\T^n\times D$. For a perturbation $u\in\cA_\sigma$ not depending on the parameter this reads
$H_\eps=H_0+\eps u$, and $\eps$ may be any real number; in this case we put $R=\infty$ below.

\begin{definition}\label{def:DP}
The pair $(H_0,G)$ has the \emph{diffusion property} if the following holds. For every $c\in\R$,
every pair of points $p_1,p_2$ of one connected component of the level set
$\{p\in D:\ H_0(p)=c\}$, and every pair of open sets $V_1,V_2\subset\T^n\times D$ with
$\T^n\times\{p_i\}\subset V_i$, there is $\eps_0\in(0,R)$ such that for every real $\eps$ with
$0<|\eps|<\eps_0$ the Hamiltonian system defined by $H_\eps$ has a solution
\[
 z:[0,T]\longrightarrow\T^n\times D,\qquad T>0,\qquad z(0)\in V_1,\quad z(T)\in V_2 .
\]
\end{definition}

A threshold $\eps_0$ can always be decreased. Hence the diffusion property of $(H_0,G)$ is not
affected if $G$ is restricted to a smaller disc $\Disc_{R'}$, $R'<R$; and for a perturbation $u$
not depending on the parameter it does not matter whether $u$ is regarded as an element of
$\cA_\sigma$, with $R=\infty$, or of $\fF_{\sigma,R}$ for some finite $R$.

\begin{maintheorem}[families of perturbations]\label{thm:A}
There is an open dense subset $\fH$ of\/ $\Xz$ with the following property. For every
$H_0\in\fH$ and all $\sigma,R>0$ there is a dense $G_\delta$ subset
$\cG=\cG(H_0,\sigma,R)$ of\/ $\fF_{\sigma,R}$ such that
\begin{enumerate}[label=\textup{(\roman*)},leftmargin=*]
\item for every tail $A$ the set $\cG\cap(A+\cA_\sigma)$ is a dense $G_\delta$ subset of the
slice $A+\cA_\sigma$;
\item for every $G\in\cG$ the pair $(H_0,G)$ has the diffusion property.
\end{enumerate}
\end{maintheorem}

\begin{maintheorem}[perturbations not depending on the parameter]\label{thm:B}
For every $H_0\in\fH$ and every $\sigma>0$ there is a dense $G_\delta$ subset
$\cS=\cS(H_0,\sigma)$ of the unit sphere $\Sph(\cA_\sigma)$ such that for every $u\in\cS$ the
pair $(H_0,u)$ has the diffusion property.
\end{maintheorem}

\begin{maintheorem}[joint genericity]\label{thm:C}
Let $\sigma,R>0$ and let $\cY$ be one of the spaces $\fF_{\sigma,R}$, a slice $A+\cA_\sigma$, or
the sphere $\Sph(\cA_\sigma)$. The set of pairs $(H_0,G)\in\Xz\times\cY$ having the diffusion
property is residual in $\Xz\times\cY$.
\end{maintheorem}

The set $\fH$ is described explicitly in Part~II by finitely many conditions on the jets of
$H_0$ of bounded order at the points of $\overline D$ and on the values of $H_0$ at its
critical points in $\overline D$ \textup{(}Definition~\ref{def:class}\textup{)}. It does not
depend on $\sigma$ and $R$, and no convexity of $H_0$ is assumed.

\begin{remark}[what is and what is not asserted]\label{rem:scope}
\begin{enumerate}[label=\textup{(\arabic*)},leftmargin=*]
\item \emph{All small parameters.} In Definition~\ref{def:DP} the solution exists for every
$\eps$ with $0<|\eps|<\eps_0$, of either sign. No sequence of parameters and no exceptional set
of parameters is involved.
\item \emph{Energy.} The Hamiltonian $H_\eps$ is constant along the solution $z$. The value of
this constant is not prescribed: it is chosen in the course of the proof, it depends on $\eps$,
and it need not be equal to $c$.
\item \emph{Order of choices.} The set $\cG$ is chosen before the points $p_1,p_2$ and the
neighbourhoods $V_1,V_2$, while the threshold $\eps_0$ depends on all the data
$H_0,G,p_1,p_2,V_1,V_2$. We do not claim a threshold common to all pairs of tori, an estimate
of the time $T$, or a single orbit visiting a prescribed list of more than two neighbourhoods.
\item \emph{Topology.} Genericity is understood in the fixed Banach spaces of
Definition~\ref{def:spaces}: the complex neighbourhood $\DC$ is fixed before $\fH$ is chosen,
and $\sigma$ and $R$ are fixed before $\cG$ is chosen. We make no claim about spaces of germs
with variable domains.
\item \emph{Slices.} By part~\textup{(i)} of Theorem~\ref{thm:A} one can prescribe all the
coefficients of the positive powers of $\eps$ in $G$ and choose only the term $G(0)$
generically. The set of suitable terms $G(0)$ depends on the tail.
Theorem~\ref{thm:B} is not a formal consequence of part~\textup{(ii)} of Theorem~\ref{thm:A},
because the families not depending on the parameter form a closed subspace of
$\fF_{\sigma,R}$ with empty interior; it follows from part~\textup{(i)} for the zero tail and
an additional argument.
\end{enumerate}
\end{remark}

\begin{remark}[Arnold's formulation]\label{rem:arnold}
In \cite[Section~1.8, Conjecture~1]{Arnold94} the system is written as
$H=H_0(p)+\eps H_1(p,q,\eps)$ with analytic data, $n>2$ degrees of freedom and angles of period
$2\pi$; the two tori are taken on a connected level surface of $H_0$ in the space of actions,
the data are generic, and $\eps\ne0$ is small. Theorem~\ref{thm:A} is a statement of this form.
The dependence of the perturbation on $\eps$ and both signs of $\eps$ are included, and the
energy of the connecting orbit is not prescribed, as in the conjecture. The conjecture does not
specify a topology in which genericity is understood; ours is fixed in
Definition~\ref{def:spaces}. We work in a bounded domain of actions, and connectedness is
understood inside this domain. A detailed comparison, and the relation to the earlier
formulation of \cite{Arnold64}, are given in Section~\ref{sec:intro}.
\end{remark}

The assumption that $p_1$ and $p_2$ lie on one connected component cannot be replaced by the
equality $H_0(p_1)=H_0(p_2)$, as the following example shows.

\begin{example}\label{ex:components}
Let $D$ be the open ball of radius $3$ centred at the origin and
\[
 H_0(p)=(p_1^2-1)^2+\sum_{j=2}^np_j^2 .
\]
The points $p^\pm=(\pm\sqrt{3/2},0,\dots,0)$ satisfy $H_0(p^\pm)=1/4$, and $H_0(p)\ge1$ whenever
$p_1=0$. Let $D^\pm\subset D$ be balls centred at $p^\pm$ on which $H_0<3/8$. If $F$ is a
real-analytic function on $\T^n\times D$ with $\sup|F|<1/8$, then $H_0+F<1/2$ on
$\T^n\times D^\pm$ and $H_0+F>7/8$ on $\T^n\times(D\cap\{p_1=0\})$. Since $H_0+F$ is constant along
solutions and $p_1$ has opposite signs on $D^+$ and $D^-$, no solution of the system defined by
$H_0+F$ inside $\T^n\times D$ joins $\T^n\times D^+$ to $\T^n\times D^-$. For every family $G$ the
perturbation $F=\eps G(\eps)$ satisfies the bound $\sup|F|<1/8$ when $|\eps|$ is small.

The same holds, with slightly different constants, for every integrable part $\widetilde H$
sufficiently close to $H_0$ in $\Xz$. Moreover, since $p^\pm$ are regular points of $H_0$, the
sets $H_0(D^+)$ and $H_0(D^-)$ contain a common interval around $1/4$, and so do
$\widetilde H(D^+)$ and $\widetilde H(D^-)$. Thus there are points $\tilde p^\pm\in D^\pm$ with
$\widetilde H(\tilde p^+)=\widetilde H(\tilde p^-)$ whose tori cannot be joined. Hence the
diffusion property would fail on a nonempty open set of integrable parts if the points $p_1,p_2$
were allowed to lie on different components of a level set. The function $H_0$ itself does not
belong to the class\/ $\fH$ of Definition~\ref{def:class}, because its two minima
$(\pm1,0,\dots,0)$ have the same value $0$; but this open set meets\/ $\fH$, which is dense.
\end{example}

\section{The exclusion property and the reduction theorem}\label{sec:reduction}

In this section we isolate the property of an integrable part $H_0$ from which
Theorems~\ref{thm:A}--\ref{thm:C} follow by arguments of general nature
(Theorem~\ref{thm:reduction}), and we state the theorem which asserts this property for an open
dense set of integrable parts (Theorem~\ref{thm:verification}). The first theorem is proved in
Section~\ref{sec:proof-reduction}; the proof of the second one occupies Parts~II--IX.

Except in Theorem~\ref{thm:verification}, the number $\sigma>0$ is fixed in this section and
$X=\cA_\sigma$.

\subsection{Admissible pairs}\label{ss:admissible}

\begin{definition}\label{def:morse}
A function $H_0\in\Xz$ is \emph{Morse with distinct critical values on $D$} if every critical
point of $H_0|_D$ is nondegenerate and $H_0$ takes different values at different critical points
lying in $D$.
\end{definition}

The critical points of such a function are isolated in $D$, so there are countably many of
them; they may accumulate at the boundary of $D$. The integrable parts of the class $\fH$
constructed in Part~II satisfy the stronger condition \ref{H1} on $\overline D$, and hence on a
neighbourhood of $\overline D$, since nondegenerate critical points are isolated; but only the
property of Definition~\ref{def:morse} is used in Part~I.

A \emph{rational ball} is an open Euclidean ball in $\R^n$ with centre in $\Q^n$ and rational
radius.

\begin{definition}\label{def:admissible}
An ordered pair $L=(D_1,D_2)$ of rational balls is \emph{admissible for $H_0$} if
$\overline D_1\cup\overline D_2\subset D$, $\overline D_1\cap\overline D_2=\varnothing$, and
there is a regular value $c$ of $H_0|_D$ such that one connected component of the level set
$\{p\in D:\ H_0(p)=c\}$ meets both $D_1$ and $D_2$. The set of admissible pairs is denoted by
$\cL(H_0)$; it is countable.
\end{definition}

\begin{definition}\label{def:transfer}
Let $L=(D_1,D_2)$ be a pair of open subsets of $D$. The \emph{transfer set}
$\cT_L=\cT_L(H_0)$ is the set of pairs $(F,E)\in X\times\R$ for which there are $T>0$ and a
solution $z:[0,T]\to\T^n\times D$ of the Hamiltonian system defined by $H_0+F$ such that
\[
 z(0)\in\T^n\times D_1,\qquad z(T)\in\T^n\times D_2,\qquad (H_0+F)\circ z\equiv E .
\]
\end{definition}

\subsection{Sectors and exclusion charts}\label{ss:charts}
For a nonempty open subset $O$ of the unit sphere $\Sph(X)$ and $\bar a>0$ the set
\[
 \Sect(O,\bar a)=\{aw:\ w\in O,\ 0<a<\bar a\}\subset X
\]
is called a \emph{sector}.

\begin{definition}\label{def:chart}
Let $m\ge0$ be an integer. An \emph{exclusion chart of order $m$} is a map
\[
 Q:U\times B\times J\longrightarrow\R^{m+2},
\]
where $U\subset X$, $B\subset\R^m$ and $J\subset\R$ are open, together with a finite, possibly
empty, list of \emph{directions} $P_1,\dots,P_\ell\in X$, such that the following two conditions
hold. A point of $U\times B\times J$ is written $(F,x,E)$.
\begin{enumerate}[label=\textup{(Q\arabic*)},leftmargin=*]
\item\label{Q1} \emph{Regularity.} The map $Q$ is continuous. At every point $(F,x,E)$ the
partial derivatives $D_xQ$ and $\partial_EQ$ exist, and for every $P\in X$ the \emph{first
variation}
\[
 \dvar Q(F,x,E)[P]=\lim_{s\to0}\frac{Q(F+sP,x,E)-Q(F,x,E)}{s}
\]
exists and is linear in $P$. The maps $(F,x,E)\mapsto D_xQ(F,x,E)$,
$(F,x,E)\mapsto\partial_EQ(F,x,E)$ and
\[
 U\times B\times J\times X\ni(F,x,E,P)\longmapsto\dvar Q(F,x,E)[P]
\]
are continuous.
\item\label{Q2} \emph{Rank at fixed energy.} At every zero $(F,x,E)$ of $Q$ the linear map
\[
 \R^\ell\times\R^m\longrightarrow\R^{m+2},\qquad
 (s,\xi)\longmapsto\sum_{\nu=1}^\ell s_\nu\,\dvar Q(F,x,E)[P_\nu]+D_xQ(F,x,E)\,\xi ,
\]
is surjective.
\end{enumerate}
The set
\[
 \cZ(Q)=\bigl\{(F,E)\in U\times J:\ Q(F,x,E)=0\ \text{for some }x\in B\bigr\}
\]
is called the \emph{shadow} of the chart.
\end{definition}

Thus an exclusion chart is a system of $m+2$ equations in $m$ unknowns $x$ depending on the
perturbation $F$ and on the energy $E$. Condition~\ref{Q2} says that at the solutions the
equations are independent with respect to the unknowns and to finitely many directions of
variation of the perturbation, the energy being kept fixed. The derivative $\partial_EQ$ does
not enter~\ref{Q2}. If $\ell=0$, condition~\ref{Q2} can hold only if $Q$ has no zeros.

Condition~\ref{Q1} is weaker than continuous Fr\'echet differentiability with respect to $F$,
but it suffices for the chain rule along continuously differentiable curves in $X$
(Lemma~\ref{lem:substitution}). In particular $Q$ is of class $C^1$ on $(U\cap X')\times B\times J$
for every finite-dimensional affine subspace $X'$ of $X$.

\subsection{The exclusion property}\label{ss:exclusion}

\begin{definition}\label{def:exclusion}
Let $H_0\in\Xz$ and let $L$ be a pair of open subsets of $D$. The triple $(H_0,\sigma,L)$ has
the \emph{exclusion property} if for every nonempty open set $O'\subset\Sph(X)$ there exist
\begin{itemize}[leftmargin=*]
\item a nonempty open set $O\subset O'$ and a number $\bar a>0$,
\item a countable family $(Q_j)_{j\in\N}$ of exclusion charts, and
\item for every $F\in\Sect(O,\bar a)$ an uncountable set $M_F\subset\R$,
\end{itemize}
such that for every $F\in\Sect(O,\bar a)$ and every $E\in M_F$
\begin{equation}\label{eq:exclusion}
 (F,E)\in\cT_L(H_0)\ \cup\ \bigcup_{j\in\N}\cZ(Q_j) .
\end{equation}
\end{definition}

In words: on a sector there is a supply $M_F$ of energies such that, unless the pair $(F,E)$
lies in the shadow of one of countably many exclusion charts, the system defined by $H_0+F$ has
on the energy level $E$ an orbit going from $\T^n\times D_1$ to $\T^n\times D_2$. Nothing is
required of the dependence of $M_F$ on $F$.

\begin{theorem}[reduction]\label{thm:reduction}
Let $H_0\in\Xz$ be Morse with distinct critical values on $D$ and let $\sigma>0$. Assume that
$(H_0,\sigma,L)$ has the exclusion property for every $L\in\cL(H_0)$. Then:
\begin{enumerate}[label=\textup{(\alph*)},leftmargin=*]
\item for every $R>0$ there is a dense $G_\delta$ subset $\cG$ of\/ $\fF_{\sigma,R}$ which has
properties \textup{(i)} and \textup{(ii)} of Theorem~\ref{thm:A};
\item there is a dense $G_\delta$ subset $\cS$ of\/ $\Sph(\cA_\sigma)$ such that $(H_0,u)$ has
the diffusion property for every $u\in\cS$.
\end{enumerate}
Moreover, let $\fH\subset\Xz$ be an open dense set such that every $H_0\in\fH$ satisfies the
above assumptions for the given $\sigma$. Then
\begin{enumerate}[label=\textup{(\alph*)},leftmargin=*,resume]
\item for every $R>0$ and every $\cY$ as in Theorem~\ref{thm:C}, the set of pairs
$(H_0,G)\in\Xz\times\cY$ having the diffusion property is residual in $\Xz\times\cY$.
\end{enumerate}
\end{theorem}

\begin{theorem}[verification]\label{thm:verification}
There is an open dense subset $\fH$ of\/ $\Xz$ such that every $H_0\in\fH$ is Morse with
distinct critical values on $D$ and, for every $\sigma>0$ and every $L\in\cL(H_0)$, the triple
$(H_0,\sigma,L)$ has the exclusion property. Moreover, the sets $M_F$ in
Definition~\ref{def:exclusion} can be taken compact, contained in an interval $\cI$ of positive
length which does not depend on $F\in\Sect(O,\bar a)$, and of Lebesgue measure greater than
$\tfrac34|\cI|$.
\end{theorem}

Theorems~\ref{thm:A}, \ref{thm:B} and \ref{thm:C} follow at once from
Theorems~\ref{thm:reduction} and~\ref{thm:verification}. The last assertion of
Theorem~\ref{thm:verification} is stronger than what Theorem~\ref{thm:reduction} uses; it is
the form in which the sets $M_F$ are obtained.

\subsection{The three conditions}\label{ss:three}
We now describe how the exclusion property is established in the subsequent parts of the paper.
The notions which appear here in quotation marks are defined there. Let $H_0\in\fH$, let
$L=(D_1,D_2)\in\cL(H_0)$ and let $O'\subset\Sph(X)$ be open and nonempty.

\begin{enumerate}[label=\textup{(C\arabic*)},leftmargin=*]
\item\label{C1} \emph{Preparation.} There are a sector $\Sect(O,\bar a)$ with $O\subset O'$, an
interval $\cI$ and compact sets $M_F\subset\cI$ of measure greater than $\tfrac34|\cI|$,
$F\in\Sect(O,\bar a)$, such that for every $E\in M_F$ the energy level $\{H_0+F=E\}$ carries two
``prepared routes'' from $\T^n\times D_1$ to $\T^n\times D_2$, lying over disjoint subsets of
$D$. A route consists of finitely many invariant objects of the system defined by $H_0+F$,
whose description involves some auxiliary ``choices of local constructions''. With each route
and each choice a list of possible ``violations'' is associated, which are degeneracies of
these objects.
\item\label{C2} \emph{One orbit.} If, for some $F\in\Sect(O,\bar a)$, some $E\in M_F$ and some
consistent choice of the local constructions, at least one of the two routes has no violation,
then $(F,E)\in\cT_L$.
\item\label{C3} \emph{Exclusion.} There is a countable family of exclusion charts $(Q_j)$ such
that, if for some $F\in\Sect(O,\bar a)$ and $E\in M_F$ both routes have violations for every
consistent choice of the local constructions, then $(F,E)\in\cZ(Q_j)$ for some $j$.
\end{enumerate}

Conditions \ref{C1}--\ref{C3} together give \eqref{eq:exclusion}. The reason for preparing two
routes is the count of equations in~\ref{C3}. A violation on one route is described by $m_i+1$
independent equations in $m_i$ unknowns. The two routes lie over disjoint sets of actions, so
the perturbation can be varied near one of them without affecting the other, and a
simultaneous violation on both routes is described by $m+2$ independent equations in
$m=m_1+m_2$ unknowns: an exclusion chart. The two surplus equations are exactly what is needed
in Section~\ref{sec:proof-reduction}: after the substitution $F=rG(r)$ the parameter $r$ and
the energy $E$ become two additional unknowns, the system becomes square, and for a generic
family its solutions are isolated. With one surplus equation the same first-order
transversality argument would only show that the set of pairs $(r,E)$ to be excluded is small,
which does not provide a good energy for \emph{every} $r$.

\begin{remark}[rays and curves]\label{rem:rays}
The exclusion charts are applied to the perturbations $F=\eps G(\eps)$, which form a curve in
$X$ and not a ray. A statement valid along every ray $\{aw:\ a>0\}$ for small $a$ does not, by
itself, pass to such curves, even though the direction of $\eps G(\eps)$ converges. For
instance, in the punctured plane $\R^2\setminus\{0\}$ let a point be called bad if it belongs to
the relatively closed set $\{(r,r^2):\ 0<r\le1\}$. Every ray contains at most one bad point, so
on every ray all points sufficiently close to the origin are good; but the analytic curve
$r\mapsto r\,(1,r)$ consists of bad points for $0<r\le1$. For this reason the exclusion property
is formulated for all perturbations in an open sector, and in
Section~\ref{sec:proof-reduction} the genericity argument is carried out directly on the curve
$r\mapsto rG(r)$.
\end{remark}

\section{Proof of the reduction theorem}\label{sec:proof-reduction}

In Subsections~\ref{ss:substitution}--\ref{ss:targets} we fix $H_0\in\Xz$ which is Morse with
distinct critical values on $D$, and numbers $\sigma,R>0$, and we assume that $(H_0,\sigma,L)$
has the exclusion property for every $L\in\cL(H_0)$. We write
\[
 X=\cA_\sigma,\qquad Y=\fF_{\sigma,R} .
\]
For every integer $d\ge1$ the product $Y\times\R^d$ is given the metric $\|G-G'\|+|y-y'|$.

\subsection{Substitution of a family into an exclusion chart}\label{ss:substitution}
Let $Q:U\times B\times J\to\R^{m+2}$ be an exclusion chart with directions $P_1,\dots,P_\ell$.
We substitute the perturbation $F=rG(r)$, $0<r<R$, and regard $r$ and $E$ as unknowns on a par
with $x$. Put
\begin{gather*}
 \cO_Q=\bigl\{(G,x,r,E)\in Y\times\R^m\times(0,R)\times\R:\ rG(r)\in U,\ x\in B,\ E\in J\bigr\},\\
 \Phi_Q(G,y)=Q\bigl(rG(r),x,E\bigr),\qquad y=(x,r,E)\in\R^{m+2},\quad (G,y)\in\cO_Q .
\end{gather*}

\begin{lemma}\label{lem:substitution}
\begin{enumerate}[label=\textup{(\alph*)},leftmargin=*]
\item The set $\cO_Q$ is open in $Y\times\R^{m+2}$ and $\Phi_Q$ is continuous.
\item At every point of $\cO_Q$ the partial derivatives of $\Phi_Q$ with respect to $x$, $r$ and
$E$ exist and are given by
\begin{equation}\label{eq:DyPhi}
 D_x\Phi_Q=D_xQ,\qquad
 \partial_r\Phi_Q=\dvar Q\bigl[G(r)+rG'(r)\bigr],\qquad
 \partial_E\Phi_Q=\partial_EQ ,
\end{equation}
where the right-hand sides are evaluated at $(rG(r),x,E)$. These derivatives are continuous on
$\cO_Q$. In particular, for fixed $G$ the function $\Phi_Q(G,\cdot)$ is of class $C^1$; its
derivative is denoted by $D_y\Phi_Q(G,y)$.
\item Let $G\in Y$ and
$W_G=\{(s,y)\in\R^\ell\times\R^{m+2}:\ (G+\sum_\nu s_\nu P_\nu,\,y)\in\cO_Q\}$. Then $W_G$ is
open and the function
\[
 \Psi(s,y)=\Phi_Q\Bigl(G+\sum_{\nu=1}^\ell s_\nu P_\nu,\ y\Bigr),\qquad (s,y)\in W_G,
\]
is of class $C^1$. At $(s,y)=(s,x,r,E)$ one has
\begin{equation}\label{eq:DsPsi}
 \partial_{s_\nu}\Psi(s,y)=r\,\dvar Q(F,x,E)[P_\nu],\qquad
 F=r\Bigl(G(r)+\sum_\nu s_\nu P_\nu\Bigr),
\end{equation}
and $D_y\Psi(s,y)=D_y\Phi_Q(G+\sum_\nu s_\nu P_\nu,y)$.
\end{enumerate}
\end{lemma}

\begin{proof}
(a) By Lemma~\ref{lem:spaces}(d) the map $(G,r)\mapsto rG(r)$ is continuous from
$Y\times(0,R)$ to $X$. The assertion follows since $U$, $B$, $J$ are open and $Q$ is continuous.

(b) The formulas for $D_x\Phi_Q$ and $\partial_E\Phi_Q$ are obvious. Fix $(G,x,r,E)\in\cO_Q$
and let $F(\rho)=\rho G(\rho)$. By Lemma~\ref{lem:spaces}(d) this is a continuously
differentiable curve in $X$ with $F'(\rho)=G(\rho)+\rho G'(\rho)$. For small $h\neq0$ put
$\Delta_h=F(r+h)-F(r)$. Since $U$ is open and $\Delta_h\to0$, the segment
$\{F(r)+t\Delta_h:\ 0\le t\le1\}$ lies in $U$ when $|h|$ is small. By the definition of the
first variation the function $t\mapsto Q(F(r)+t\Delta_h,x,E)$ is differentiable on $[0,1]$ with
derivative $\dvar Q(F(r)+t\Delta_h,x,E)[\Delta_h]$, which is continuous in $t$ by~\ref{Q1}.
Using the linearity of the first variation we get
\[
 \frac{Q(F(r+h),x,E)-Q(F(r),x,E)}{h}
 =\int_0^1\dvar Q\bigl(F(r)+t\Delta_h,x,E\bigr)\bigl[\Delta_h/h\bigr]\,dt .
\]
As $h\to0$ we have $F(r)+t\Delta_h\to F(r)$ uniformly in $t$ and $\Delta_h/h\to F'(r)$ in $X$.
By the joint continuity in~\ref{Q1} the integrand converges, uniformly in $t\in[0,1]$, to
$\dvar Q(F(r),x,E)[F'(r)]$. This proves the formula for $\partial_r\Phi_Q$.

By Lemma~\ref{lem:spaces}(d) the map
\[
 (G,r)\longmapsto\bigl(rG(r),\ G(r)+rG'(r)\bigr)\in X\times X
\]
is continuous. The three expressions in \eqref{eq:DyPhi} are compositions of this map with the
continuous maps of~\ref{Q1}; hence they are continuous on $\cO_Q$. A function of $y$ whose
partial derivatives exist and are continuous is of class $C^1$.

(c) The map $(s,y)\mapsto(G+\sum_\nu s_\nu P_\nu,y)$ is continuous from $\R^\ell\times\R^{m+2}$
to $Y\times\R^{m+2}$, so $W_G$ is open by (a). We have
$\Psi(s,y)=Q(rG(r)+r\sum_\nu s_\nu P_\nu,x,E)$, and \eqref{eq:DsPsi} follows from the definition
and the linearity of the first variation. The formula for $D_y\Psi$ is (b) applied to the family
$G+\sum_\nu s_\nu P_\nu$. All first partial derivatives of $\Psi$ are continuous on $W_G$
by~\ref{Q1} and by (b), so $\Psi$ is of class $C^1$.
\end{proof}

\subsection{Nondegenerate zeros}\label{ss:nondegenerate}
For an exclusion chart $Q$ of order $m$ let $\cN_Q$ be the set of all $G\in Y$ such that
\[
 \det D_y\Phi_Q(G,y)\neq0\qquad\text{for every }y\text{ with }(G,y)\in\cO_Q,\ \Phi_Q(G,y)=0 ,
\]
and for $G\in Y$ let
\[
 Z_Q(G)=\bigl\{E\in\R:\ \Phi_Q(G,x,r,E)=0\ \text{for some }(x,r)\text{ with }(G,x,r,E)\in\cO_Q\bigr\}.
\]
Note that $\Phi_Q(G,\cdot)$ is a system of $m+2$ equations in the $m+2$ unknowns $(x,r,E)$,
and that in the definition of $Z_Q(G)$ the parameter $r$ runs over the whole interval $(0,R)$.

\begin{proposition}\label{prop:nondegenerate}
\begin{enumerate}[label=\textup{(\alph*)},leftmargin=*]
\item $\cN_Q$ is a $G_\delta$ subset of\/ $Y$.
\item For every tail $A$ the set $\cN_Q\cap(A+X)$ is dense in the slice $A+X$. In particular
$\cN_Q$ is dense in $Y$.
\item If $G\in\cN_Q$, then $Z_Q(G)$ is countable.
\end{enumerate}
\end{proposition}

\begin{proof}
(a) By Lemma~\ref{lem:substitution} the set
\[
 \cZ^{\rm deg}=\bigl\{(G,y)\in\cO_Q:\ \Phi_Q(G,y)=0,\ \det D_y\Phi_Q(G,y)=0\bigr\}
\]
is closed in $\cO_Q$. For an integer $j\ge1$ let $\cK_j$ be the set of all
$(G,y)\in\cZ^{\rm deg}$ such that $|y|\le j$ and the distance from $(G,y)$ to the complement of
$\cO_Q$ in $Y\times\R^{m+2}$ is at least $1/j$. A limit of points of $\cK_j$ lies at distance at
least $1/j$ from the complement of $\cO_Q$, hence in $\cO_Q$, hence in $\cZ^{\rm deg}$; thus
$\cK_j$ is closed in $Y\times\R^{m+2}$. Since $\cK_j\subset Y\times\{|y|\le j\}$ and the ball
$\{|y|\le j\}$ is compact, the projection $\pi_Y(\cK_j)$ of $\cK_j$ to $Y$ is closed. Finally
$\cO_Q$ is open, so $\cZ^{\rm deg}=\bigcup_j\cK_j$ and
$Y\setminus\cN_Q=\pi_Y(\cZ^{\rm deg})=\bigcup_j\pi_Y(\cK_j)$ is an $F_\sigma$ set.

(b) Let $G\in A+X$ and $\eta>0$. If $\ell=0$, then $Q$ has no zeros by~\ref{Q2}, so $\Phi_Q$ has
no zeros and $\cN_Q=Y$. Let $\ell\ge1$ and let $W_G$ and $\Psi$ be as in
Lemma~\ref{lem:substitution}(c). At a zero $(s,y)$ of $\Psi$ the derivative of $\Psi$ with
respect to $(s,x)$ is, by \eqref{eq:DyPhi} and \eqref{eq:DsPsi}, the matrix with columns
\[
 r\,\dvar Q(F,x,E)[P_1],\ \dots,\ r\,\dvar Q(F,x,E)[P_\ell],\qquad D_xQ(F,x,E),
\]
where $(F,x,E)$ is a zero of $Q$. Since $r>0$, this matrix has rank $m+2$ by~\ref{Q2}.
Therefore $\Xi=\Psi^{-1}(0)$ is either empty or a $C^1$ submanifold of $W_G$ of dimension
\[
 \ell+(m+2)-(m+2)=\ell .
\]
Let $\pi:\Xi\to\R^\ell$, $\pi(s,y)=s$. This is a $C^1$ map between manifolds of the same
dimension, so by Lemma~\ref{lem:sard} the set of its critical values has Lebesgue measure zero.
Let $s$ be a regular value of $\pi$ and let $(s,y)\in\Xi$. The tangent space of $\Xi$ at $(s,y)$
is the kernel of $D\Psi(s,y)$, and $d\pi$ is injective on it; a vector $(0,v)$ belongs to this
kernel if and only if $D_y\Psi(s,y)v=0$. Hence $D_y\Psi(s,y)$ is injective, and being a square
matrix it is invertible. By Lemma~\ref{lem:substitution}(c) this means that
$G+\sum_\nu s_\nu P_\nu\in\cN_Q$ for every regular value $s$ of $\pi$. Choosing a regular value
with $\sum_\nu|s_\nu|\,\|P_\nu\|<\eta$ we obtain an element of $\cN_Q\cap(A+X)$ at distance less
than $\eta$ from $G$. The last assertion of (b) follows because every element of $Y$ lies in a
slice.

(c) Let $G\in\cN_Q$. By Lemma~\ref{lem:substitution}(b) the function $\Phi_Q(G,\cdot)$ is of
class $C^1$ on the open set $\{y:\ (G,y)\in\cO_Q\}$, and its derivative is invertible at each of
its zeros. By the inverse function theorem the zeros are isolated. A discrete subset of
$\R^{m+2}$ is countable, hence so is its projection $Z_Q(G)$ to the $E$-axis.
\end{proof}

\subsection{Entering a sector}\label{ss:entering}
For an open set $O\subset\Sph(X)$ put
\[
 \cE(O)=\bigl\{G\in Y:\ G(0)\neq0,\ G(0)/\|G(0)\|\in O\bigr\}.
\]

\begin{lemma}\label{lem:entering}
\begin{enumerate}[label=\textup{(\alph*)},leftmargin=*]
\item If $O$ is open and dense in $\Sph(X)$, then $\cE(O)$ is open and dense in $Y$, and
$\cE(O)\cap(A+X)$ is open and dense in $A+X$ for every tail $A$.
\item Let $O\subset\Sph(X)$ be open, $\bar a>0$ and $G\in\cE(O)$. Then there is $h\in(0,R)$ such that
$rG(r)\in\Sect(O,\bar a)$ for all $r\in(0,h]$.
\end{enumerate}
\end{lemma}

\begin{proof}
(a) The cone $\{F\in X\setminus\{0\}:\ F/\|F\|\in O\}$ is open and dense in $X$. The evaluation
$G\mapsto G(0)$ is continuous from $Y$ to $X$, so $\cE(O)$ is open. On the slice of a tail $A$
the evaluation is the isometry $A+F\mapsto F$ onto $X$, so $\cE(O)\cap(A+X)$ is open and dense in
the slice. Since every element of $Y$ lies in a slice, $\cE(O)$ is dense in $Y$.

(b) By Lemma~\ref{lem:spaces}(d) the map $r\mapsto G(r)$ is continuous on $[0,R)$, and
$G(0)\ne0$. Hence $G(r)\neq0$, $G(r)/\|G(r)\|\in O$ and $r\|G(r)\|<\bar a$ for all sufficiently
small $r\ge0$.
\end{proof}

\subsection{The residual set and admissible pairs}\label{ss:residual}
The map
\[
 \inv:Y\to Y,\qquad (\inv G)(\theta,p,z)=-G(\theta,p,-z),
\]
is a linear isometric involution, and
\begin{equation}\label{eq:involution}
 (-r)\,G(-r)=r\,(\inv G)(r)\qquad(0<r<R).
\end{equation}
If $A$ is a tail, then $\inv A$ is a tail and $\inv(A+F)=\inv A-F$ for $F\in X$; thus $\inv$
maps the slice of $A$ isometrically onto the slice of $\inv A$.

Let $(O'_k)_{k\in\N}$ be a countable base of the topology of $\Sph(X)$ consisting of nonempty
sets; it exists because $X$ is separable. For every $L\in\cL(H_0)$ and every $k$ the exclusion
property applied to $O'_k$ gives a nonempty open set $O_{L,k}\subset O'_k$, a number
$\bar a_{L,k}>0$, exclusion charts $Q_{L,k,j}$, $j\in\N$, and uncountable sets $M^{L,k}_F$,
$F\in\Sect(O_{L,k},\bar a_{L,k})$, for which \eqref{eq:exclusion} holds. The set
$O_L=\bigcup_kO_{L,k}$ is open and dense in $\Sph(X)$. We define
\begin{equation}\label{eq:defG}
 \cG=\bigcap_{L\in\cL(H_0)}\Bigl(\cE(O_L)\cap\inv^{-1}\cE(O_L)\Bigr)\ \cap
 \bigcap_{L,k,j}\Bigl(\cN_{Q_{L,k,j}}\cap\inv^{-1}\cN_{Q_{L,k,j}}\Bigr).
\end{equation}

\begin{proposition}\label{prop:pairs}
\begin{enumerate}[label=\textup{(\alph*)},leftmargin=*]
\item $\cG$ is a dense $G_\delta$ subset of\/ $Y$, and $\cG\cap(A+X)$ is a dense $G_\delta$
subset of $A+X$ for every tail $A$.
\item For every $G\in\cG$ and every $L\in\cL(H_0)$ there is $\eps_L(G)\in(0,R)$ such that for
every real $\eps$ with $0<|\eps|<\eps_L(G)$ there is $E\in\R$ with
$(\eps G(\eps),E)\in\cT_L(H_0)$.
\end{enumerate}
\end{proposition}

\begin{proof}
(a) Let $A$ be a tail. By Lemma~\ref{lem:entering}(a) and
Proposition~\ref{prop:nondegenerate}(a),(b) the traces of the sets $\cE(O_L)$ and $\cN_Q$ on
the slice of $A$ and on the slice of $\inv A$ are dense $G_\delta$ subsets of these slices.
Since $\inv$ is an isometry of the first slice onto the second, the traces of
$\inv^{-1}\cE(O_L)$ and $\inv^{-1}\cN_Q$ on the slice of $A$ are dense $G_\delta$ subsets of it
as well. The slice is a complete metric space and the intersection \eqref{eq:defG} is
countable, so $\cG\cap(A+X)$ is a dense $G_\delta$ subset of $A+X$ by the Baire category
theorem. The same argument in $Y$ shows that $\cG$ is a dense $G_\delta$ subset of $Y$.

(b) Let $G\in\cG$ and $L\in\cL(H_0)$. The set
\[
 Z(G)=\bigcup_{L,k,j}\Bigl(Z_{Q_{L,k,j}}(G)\cup Z_{Q_{L,k,j}}(\inv G)\Bigr)
\]
is countable by Proposition~\ref{prop:nondegenerate}(c). Let $G^+=G$ and $G^-=\inv G$. Both
belong to $\cE(O_L)$, so there are indices $k_\pm$ with
$G^\pm(0)/\|G^\pm(0)\|\in O_{L,k_\pm}$, and by Lemma~\ref{lem:entering}(b) there is
$\eps_L(G)\in(0,R)$ such that
\[
 rG^\pm(r)\in\Sect\bigl(O_{L,k_\pm},\bar a_{L,k_\pm}\bigr)\qquad\text{for all }r\in(0,\eps_L(G)).
\]
Let $0<|\eps|<\eps_L(G)$, let $r=|\eps|$, and let $\pm$ be the sign of $\eps$. By
\eqref{eq:involution} the perturbation $F=\eps G(\eps)$ equals $rG^\pm(r)$, so it belongs to the
sector with index $k=k_\pm$. The set $M^{L,k}_F$ is uncountable; choose
\[
 E\in M^{L,k}_F\setminus Z(G).
\]
Suppose that $(F,E)\notin\cT_L(H_0)$. Then by \eqref{eq:exclusion} there are $j$ and $x$ with
$Q(F,x,E)=0$, where $Q=Q_{L,k,j}$. This means that
\[
 (G^\pm,x,r,E)\in\cO_Q\qquad\text{and}\qquad\Phi_Q(G^\pm,x,r,E)=0 .
\]
Then $E\in Z_Q(G^\pm)\subset Z(G)$, a contradiction.
\end{proof}

Observe that the countable set $Z(G)$ of excluded energies is the same for all $\eps$, whereas
the set $M^{L,k}_F$ from which the energy is chosen depends on $F=\eps G(\eps)$. For every
$\eps$ the whole set $M^{L,k}_F\setminus Z(G)$ consists of suitable energies; in particular, if
$M^{L,k}_F$ is measurable, the suitable energies have the same measure as $M^{L,k}_F$.

\subsection{Arbitrary targets}\label{ss:targets}

\begin{lemma}\label{lem:targets}
Let $H_0\in\Xz$ be Morse with distinct critical values on $D$. Let $p_1,p_2$ be points of one
connected component of a level set $\{p\in D:\ H_0(p)=c\}$, and let $\beta_1\ni p_1$,
$\beta_2\ni p_2$ be open subsets of $D$. Then either $\beta_1\cap\beta_2\neq\varnothing$, or
there is an admissible pair $(D_1,D_2)\in\cL(H_0)$ with $D_1\subset\beta_1$ and
$D_2\subset\beta_2$.
\end{lemma}

\begin{proof}
Let $\Lambda=\{p\in D:\ H_0(p)=c\}$ and let $\cC$ be the component of $\Lambda$ containing
$p_1$ and $p_2$. We may assume $p_1\ne p_2$. By assumption $\Lambda$ contains at most one
critical point $q$ of $H_0$. If it does, the Morse lemma \cite[Lemma~2.2]{Milnor63} gives
integers $n_+,n_-\ge0$ with $n_++n_-=n$, an open neighbourhood $N\subset D$ of $q$, a number
$a>0$ and a diffeomorphism $\psi$ of $N$ onto the open ball
$\Ball_a\subset\R^{n_+}\times\R^{n_-}$ of radius $a$ centred at the origin such that
$\psi(q)=0$ and
\[
 H_0\circ\psi^{-1}(u,v)=c+|u|^2-|v|^2,\qquad (u,v)\in\Ball_a .
\]

\emph{Step 1: $\cC$ is path connected.} Near its regular points $\Lambda$ is a submanifold.
Near $q$ it is the image under $\psi^{-1}$ of the cone $\{|u|=|v|\}\cap\Ball_a$, each point
$(u,v)$ of which is joined to the vertex by the segment $t\mapsto(tu,tv)$, $0\le t\le1$, lying
in the cone. Hence $\Lambda$ is locally path connected, and its connected component $\cC$ is
path connected.

\emph{Step 2: reduction to regular points.} If $q$ is a local extremum of $H_0$, that is,
$n_+=0$ or $n_-=0$, then $q$ is an isolated point of $\Lambda$, so $\{q\}$ is a component of
$\Lambda$ and $q\notin\cC$. Suppose that $q\in\cC$; then $n_+\ge1$ and $n_-\ge1$, the cone
contains points different from the vertex arbitrarily close to it, their images under
$\psi^{-1}$ are regular points of $H_0$, and they belong to $\cC$ because they are joined to $q$
inside $\Lambda$. Therefore, replacing $p_i$ by such a point of $\beta_i$ if $p_i=q$, we may
assume that $p_1\neq p_2$ are regular points of $H_0$. Let $\gamma:[0,1]\to\cC$ be a path from
$p_1$ to $p_2$.

\emph{Step 3: displacement to a nearby level.} On the open set
$D_{\rm reg}=\{p\in D:\ \nabla H_0(p)\neq0\}$ consider the vector field
$\xi=\nabla H_0/|\nabla H_0|^2$ and its local flow $\varphi^t$. Since $dH_0(\xi)=1$,
\begin{equation}\label{eq:level-shift}
 H_0(\varphi^t(p))=H_0(p)+t .
\end{equation}
For every compact set $K\subset D_{\rm reg}$ there is $t_K>0$ such that $\varphi^t$ is defined on
$K$ with values in $D_{\rm reg}$ for $|t|\le t_K$. The critical points of $H_0|_D$ are isolated,
so the set of critical values of $H_0|_D$ is countable; in particular, every interval contains
regular values.

Suppose first that $\gamma$ does not pass through a critical point, and let $K=\gamma([0,1])$.
For $|t|\le t_K$ the path $\varphi^t\circ\gamma$ lies in $\{H_0=c+t\}\cap D$ by
\eqref{eq:level-shift}. Choose $t$ so small that $\varphi^t(p_i)\in\beta_i$ for $i=1,2$ and such
that $c+t$ is a regular value of $H_0|_D$. The points $p_i'=\varphi^t(p_i)$ are distinct and lie
in one component of the regular level $\{H_0=c+t\}\cap D$. Choosing rational balls $D_i\ni p_i'$
with $\overline D_i\subset\beta_i$ and $\overline D_1\cap\overline D_2=\varnothing$ we obtain the
required admissible pair.

Suppose now that $\gamma$ passes through $q$. Then $n_+\ge1$ and $n_-\ge1$ by Step~2. Choose
$0<a_1<a_2<a$ such that $p_1,p_2\notin\psi^{-1}(\overline\Ball_{a_1})$, and let $s_1$ and $s_2$
be the first and the last value of $s$ with $\gamma(s)\in\psi^{-1}(\overline\Ball_{a_1})$. Then
$0<s_1\le s_2<1$, and the compact set $K=\gamma([0,s_1])\cup\gamma([s_2,1])$ does not contain
$q$, so $K\subset D_{\rm reg}$. For all sufficiently small $|t|$ we have
$\varphi^t(\gamma(s_1)),\varphi^t(\gamma(s_2))\in\psi^{-1}(\Ball_{a_2})$ and
$\varphi^t(p_i)\in\beta_i$. In the chart $\psi$ the set $\{H_0=c+t\}\cap\psi^{-1}(\Ball_{a_2})$ is
\[
 S_t=\bigl\{(u,v)\in\Ball_{a_2}:\ |u|^2-|v|^2=t\bigr\}.
\]
If $n_+\ge2$ and $0<t<a_2^2$, then
\[
 S_t=\Bigl\{\bigl(\sqrt{t+|v|^2}\,\omega,\ v\bigr):\ |v|^2<\tfrac12(a_2^2-t),\
 \omega\in S^{n_+-1}\Bigr\}
\]
is homeomorphic to the product of a ball and the sphere $S^{n_+-1}$, which is connected because
$n_+\ge2$; hence $S_t$ is path connected. If $n_+=1$, then $n_-\ge2$ because $n\ge3$, and the
same argument with the roles of $u$ and $v$ exchanged shows that $S_t$ is path connected for
$-a_2^2<t<0$. Accordingly we choose $t>0$ if $n_+\ge2$ and $t<0$ if $n_+=1$, so small that the
above inclusions hold and such that $c+t$ is a regular value of $H_0|_D$. The points
$\varphi^t(\gamma(s_1))$ and $\varphi^t(\gamma(s_2))$ lie in $\psi^{-1}(S_t)$ and can be joined
by a path in $\psi^{-1}(S_t)\subset\{H_0=c+t\}\cap D$. Together with the paths
$\varphi^t\circ\gamma|_{[0,s_1]}$ and $\varphi^t\circ\gamma|_{[s_2,1]}$ this gives a path in
$\{H_0=c+t\}\cap D$ from $\varphi^t(p_1)$ to $\varphi^t(p_2)$, and we conclude as in the first
case.
\end{proof}

The hypothesis $n\ge3$ enters the proof of Theorem~\ref{thm:reduction} only here: for a saddle
of a function of two variables both nearby levels are disconnected near the saddle.

\begin{proof}[Proof of Theorem~\ref{thm:reduction}\textup{(a)}]
Let $\cG$ be the set \eqref{eq:defG}. Property~(i) of Theorem~\ref{thm:A} is
Proposition~\ref{prop:pairs}(a). To prove (ii), let $G\in\cG$ and let $p_1,p_2,V_1,V_2$ be as in
Definition~\ref{def:DP}. Since $\T^n$ is compact, there are open sets $\beta_i\subset D$ with
$p_i\in\beta_i$ and $\T^n\times\beta_i\subset V_i$. We apply Lemma~\ref{lem:targets}.

If $\beta_1\cap\beta_2\ne\varnothing$, take $z_0\in\T^n\times(\beta_1\cap\beta_2)$. For every
$\eps\in(-R,R)$ the solution of the system defined by $H_\eps$ with $z(0)=z_0$ stays in the open
set $V_1\cap V_2$ for $0\le t\le T$ with some $T>0$, so the conclusion of
Definition~\ref{def:DP} holds with any $\eps_0\in(0,R)$.

Otherwise there is $L=(D_1,D_2)\in\cL(H_0)$ with $D_i\subset\beta_i$, and we put
$\eps_0=\eps_L(G)$. By Proposition~\ref{prop:pairs}(b), for $0<|\eps|<\eps_0$ there is $E$ with
$(\eps G(\eps),E)\in\cT_L(H_0)$; by Definition~\ref{def:transfer} this gives a solution of the
system defined by $H_\eps=H_0+\eps G(\eps)$ with $z(0)\in\T^n\times D_1\subset V_1$ and
$z(T)\in\T^n\times D_2\subset V_2$.
\end{proof}

\subsection{Perturbations not depending on the parameter}\label{ss:sphere}

\begin{proof}[Proof of Theorem~\ref{thm:reduction}\textup{(b)}]
We apply part (a) with $R=1$ and with the zero tail. It gives a dense $G_\delta$ subset
$\cG_0=\cG\cap X$ of $X$ such that $(H_0,F)$ has the diffusion property for every $F\in\cG_0$;
by the remark after Definition~\ref{def:DP} it is immaterial that $F$ was regarded as an element
of $\fF_{\sigma,1}$. Write $\cG_0\setminus\{0\}=\bigcap_iW_i$ with $W_i$ open and dense in
$X\setminus\{0\}$.

For a nonempty open interval $J'\subset(0,\infty)$ with rational endpoints let
\[
 S_{i,J'}=\{u\in\Sph(X):\ \lambda u\in W_i\ \text{for some }\lambda\in J'\}.
\]
Under the homeomorphism $X\setminus\{0\}\to\Sph(X)\times(0,\infty)$, $F\mapsto(F/\|F\|,\|F\|)$,
the set $S_{i,J'}$ is the projection to the first factor of an open set, so it is open; it is
dense because $W_i$ meets $\{\lambda u:\ u\in O,\ \lambda\in J'\}$ for every nonempty open
$O\subset\Sph(X)$. Since $\Sph(X)$ is a complete metric space,
\[
 \cS=\bigcap_{i,J'}S_{i,J'}
\]
is a dense $G_\delta$ subset of $\Sph(X)$. Let $u\in\cS$. For every $i$ the set
$\{\lambda>0:\ \lambda u\in W_i\}$ is open in $(0,\infty)$ and meets every interval $J'$, so it
is dense. By the Baire category theorem there is $\lambda>0$ with
$\lambda u\in\bigcap_iW_i\subset\cG_0$. Now
\[
 H_0+\eps u=H_0+(\eps/\lambda)\,(\lambda u),
\]
so if $\eps_0$ is a threshold for the pair $(H_0,\lambda u)$ and some choice of
$p_1,p_2,V_1,V_2$ in Definition~\ref{def:DP}, then $\lambda\,\eps_0$ is a threshold for
$(H_0,u)$ and the same choice. Hence $(H_0,u)$ has the diffusion property.
\end{proof}

\subsection{Joint genericity}\label{ss:joint}
In this subsection $\fH\subset\Xz$ is an open dense set as in the last part of
Theorem~\ref{thm:reduction}, and $H_0$ is no longer fixed. Let $\cL_0$ be the countable set of
all ordered pairs $L=(D_1,D_2)$ of rational balls with
$\overline D_1\cup\overline D_2\subset D$ and $\overline D_1\cap\overline D_2=\varnothing$, and
for $L\in\cL_0$ let
\[
 A_L=\{H_0\in\Xz:\ L\in\cL(H_0)\}.
\]

\begin{lemma}\label{lem:AL-open}
For every $L\in\cL_0$ the set $A_L$ is open in $\Xz$.
\end{lemma}

\begin{proof}
Let $H_0\in A_L$. There are a regular value $c$ of $H_0|_D$ and a component of
$\{H_0=c\}\cap D$ meeting $D_1$ and $D_2$. This component is a connected submanifold of $D$, so
it contains a path $\gamma$ with $\gamma(0)\in D_1$, $\gamma(1)\in D_2$. Let
$K=\gamma([0,1])$, let $\xi=\nabla H_0/|\nabla H_0|^2$ and $\varphi^t$ be as in the proof of
Lemma~\ref{lem:targets}, and choose $t_0>0$ and a compact set $N\subset D$ such that for
$|t|\le t_0$ the flow $\varphi^t$ is defined on $K$ with values in $N$, the gradient of $H_0$
does not vanish on $N$, and $\varphi^t(\gamma(0))\in D_1$, $\varphi^t(\gamma(1))\in D_2$.

Let $\widetilde H\in\Xz$ and $\eta=\|\widetilde H-H_0\|$. By Lemma~\ref{lem:spaces}(c) we have
$|\nabla(\widetilde H-H_0)|\le n\eta/d_0$ on $N$. Hence, if $\eta$ is sufficiently small,
\[
 \frac{d}{dt}\,\widetilde H(\varphi^t(p))=1+d(\widetilde H-H_0)(\xi)\ge\tfrac12
 \qquad(p\in K,\ |t|\le t_0),
\]
and $\eta<t_0/4$. Let $|c'-c|<t_0/4$. For $p\in K$ we have $|\widetilde H(p)-c|\le\eta$, so
the increasing function $t\mapsto\widetilde H(\varphi^t(p))$ is greater than $c'$ at $t=t_0$
and less than $c'$ at $t=-t_0$. It takes the value $c'$ at exactly one point
$t=\tau(p)\in(-t_0,t_0)$, and $\tau$ is continuous on $K$. Then
$s\mapsto\varphi^{\tau(\gamma(s))}(\gamma(s))$ is a path in $\{\widetilde H=c'\}\cap D$ from a
point of $D_1$ to a point of $D_2$. By Sard's theorem \cite{Sard42} we may choose $c'$ to be a
regular value of $\widetilde H|_D$. Thus $\widetilde H\in A_L$ whenever $\eta$ is sufficiently
small.
\end{proof}

Let $\cY$ be $\fF_{\sigma,R}$, a slice, or $\Sph(\cA_\sigma)$; in the last case we put
$R=\infty$. For $L=(D_1,D_2)\in\cL_0$ and a compact set $\Lambda\subset(-R,R)\setminus\{0\}$ let
$\cV_L(\Lambda)$ be the set of all $(H_0,G)\in\Xz\times\cY$ such that for every $\eps\in\Lambda$
the system defined by $H_0+\eps G(\eps)$ has a solution $z:[0,T]\to\T^n\times D$, $T>0$, with
$z(0)\in\T^n\times D_1$ and $z(T)\in\T^n\times D_2$.

\begin{lemma}\label{lem:TL-open}
The set $\cV_L(\Lambda)$ is open in $\Xz\times\cY$.
\end{lemma}

\begin{proof}
Let $(H_0,G)\in\cV_L(\Lambda)$, let $\eps_*\in\Lambda$, and let $z_*:[0,T_*]\to\T^n\times D$ be
a corresponding solution. Choose a compact neighbourhood $N$ of $z_*([0,T_*])$ in
$\T^n\times D$. By the Cauchy estimates of Lemma~\ref{lem:spaces}(c) and by
Lemma~\ref{lem:spaces}(d), the Hamiltonian vector field of
$\widetilde H+\eps\widetilde G(\eps)$ and its first derivatives on $N$ depend continuously, in
the supremum norm on $N$, on $(\widetilde H,\widetilde G,\eps)\in\Xz\times\cY\times\Lambda$. By
the theorem on continuous dependence of solutions of ordinary differential equations on the
right-hand side, there are a neighbourhood $\cU$ of $(H_0,G)$ and $\delta>0$ such that for
$(\widetilde H,\widetilde G)\in\cU$ and $\eps\in\Lambda$, $|\eps-\eps_*|<\delta$, the solution of
the system defined by $\widetilde H+\eps\widetilde G(\eps)$ with initial point $z_*(0)$ is
defined on $[0,T_*]$, stays in $N$, and ends in the open set $\T^n\times D_2$. Covering the
compact set $\Lambda$ by finitely many such intervals and intersecting the corresponding
neighbourhoods we obtain a neighbourhood of $(H_0,G)$ contained in $\cV_L(\Lambda)$.
\end{proof}

\begin{proof}[Proof of Theorem~\ref{thm:reduction}\textup{(c)}]
For integers $j>i\ge1$ with $1/i<R$ let
$\Lambda_{i,j}=\{\eps\in\R:\ 1/j\le|\eps|\le1/i\}$, and let
\[
 \cP=(\fH\times\cY)\ \cap\bigcap_{L\in\cL_0}\Bigl[\bigl((\Xz\setminus A_L)\times\cY\bigr)\ \cup
 \bigcup_{i:\ 1/i<R}\ \bigcap_{j>i}\cV_L(\Lambda_{i,j})\Bigr].
\]
By Lemmas~\ref{lem:AL-open} and~\ref{lem:TL-open} this is a Borel subset of $\Xz\times\cY$.

Every pair $(H_0,G)\in\cP$ has the diffusion property. Indeed, $H_0\in\fH$ is Morse with
distinct critical values on $D$. Given $p_1,p_2,V_1,V_2$ as in Definition~\ref{def:DP}, we
argue as in the proof of part~(a): either a short solution through a common point of the two
neighbourhoods suffices, or there is $L=(D_1,D_2)\in\cL(H_0)$ with $\T^n\times D_i\subset V_i$.
In the second case $H_0\in A_L$, so there is $i$ with $1/i<R$ such that
$(H_0,G)\in\cV_L(\Lambda_{i,j})$ for all $j>i$, and $\eps_0=1/i$ is a threshold.

For every $H_0\in\fH$ the section $\cP_{H_0}=\{G\in\cY:\ (H_0,G)\in\cP\}$ is residual in $\cY$.
Indeed, let $\cG$ and $\cS$ be the sets given by parts (a) and (b) for this $H_0$, where in the
case of the sphere $\cG$ is the set used in the proof of part~(b), with $R=1$. If $\cY$ is
$\fF_{\sigma,R}$ or a slice, then by Proposition~\ref{prop:pairs}(b) every $G\in\cG$ satisfies
$(H_0,G)\in\cV_L(\Lambda_{i,j})$ for all $L\in\cL(H_0)$ and all
$j>i>\max(1/R,1/\eps_L(G))$; hence $\cG\cap\cY\subset\cP_{H_0}$, and $\cG\cap\cY$ is a dense
$G_\delta$ subset of $\cY$ by Proposition~\ref{prop:pairs}(a). If $\cY=\Sph(\cA_\sigma)$, then
for $u\in\cS$ there is $\lambda>0$ with $\lambda u\in\cG$, as shown in the proof of part~(b).
For $L\in\cL(H_0)$ the system defined by $H_0+\eps u=H_0+(\eps/\lambda)(\lambda u)$ then has the
required solution whenever $0<|\eps|<\lambda\,\eps_L(\lambda u)$, so
$(H_0,u)\in\cV_L(\Lambda_{i,j})$ for all $j>i>1/(\lambda\,\eps_L(\lambda u))$, and
$\cS\subset\cP_{H_0}$.

Thus $\cP$ is a Borel set whose sections over the points of the open dense set $\fH$ are
residual. Since $\Xz$ and $\cY$ are separable complete metric spaces, the Kuratowski--Ulam
theorem \cite[Theorem~8.41]{Kechris95} implies that $\cP$ is residual in $\Xz\times\cY$.
\end{proof}

\part{Geometry of the unperturbed system}\label{part:geometry}

\section{The frequency map on an energy level}\label{sec:frequency}

In this part we study the unperturbed system only. Throughout the part $H$ denotes an
integrable part $H_0\in\Xz$, regarded as a real-analytic function on a neighbourhood of
$\overline D$ in $\R^n$; we write
\[
 g=\nabla H,\qquad m=n-1,\qquad l=n-2 ,
\]
and $\Lambda_E=\{p\in D:\ H(p)=E\}$ for the level sets. The vector $g(p)$ is the frequency
vector of the unperturbed torus over $p$. In this section we collect the pointwise notions and
the formulas which describe how the direction of $g$ varies along a level set. No genericity is
assumed here; the class $\fH$ is introduced in Section~\ref{sec:class}.

\subsection{The restricted Hessian and the frequency direction}\label{ss:hessian}
Let $g(p)\neq0$. We put
\[
 T_p=\{x\in\R^n:\ g(p)\cdot x=0\},\qquad
 \cQ_p(x,x')=x\cdot H''(p)\,x'\quad(x,x'\in T_p).
\]
Thus $T_p$ is the tangent space at $p$ of the level set through $p$, and $\cQ_p$ is the
restriction of the Hessian to it. A vector $k\in\R^n$ is \emph{resonant at $p$} if
$k\cdot g(p)=0$, that is, if $k\in T_p$. The \emph{frequency direction} of $p$ is the point
\[
 \gamma(p)=[g(p)]\in\PP^{n-1}
\]
of the real projective space $\PP^{n-1}=\PP(\R^n)$. If $k\in\ker\cQ_p$, then $H''(p)k$ is
orthogonal to $T_p$, so
\begin{equation}\label{eq:mu}
 H''(p)\,k=\mu\,g(p)\qquad\text{for some }\mu=\mu(k)\in\R .
\end{equation}

\subsection{Clock charts}\label{ss:clock}
Let $M\in GL(n,\R)$ have rows $k_1,\dots,k_n$. We use the linear coordinates
$(z,P)\in\R^m\times\R$ on the space of actions defined by
\[
 p=\sum_{i=1}^mz_ik_i+Pk_n ,
\]
and we write $H^M(z,P)=H(p)$. Then $\partial_{z_i}H^M=k_i\cdot g$ and
$\partial_PH^M=k_n\cdot g$. If $M\in GL(n,\Z)$, then $\varphi=M\theta$ are angular coordinates
on $\T^n$ and $(\varphi,z,P)$ are symplectic coordinates, since
$p\cdot d\theta=(z,P)\cdot d\varphi$; the last angle $\varphi_n=k_n\cdot\theta$ will play the
role of time, and we call it the \emph{clock}.

\begin{definition}\label{def:clock}
The matrix $M$ is a \emph{clock chart} on an open set $N\subset D$ if
\[
 \nu:=k_n\cdot g>0\qquad\text{on }N .
\]
The functions $\omega_i=(k_i\cdot g)/\nu$, $1\le i\le m$, are the \emph{frequencies} of the
chart; $\omega=(\omega_1,\dots,\omega_m)$. The chart is \emph{integer} if $M\in GL(n,\Z)$.
\end{definition}

Since $Mg=\nu\,(\omega,1)$, the vector $\omega$ is the expression of the frequency direction
$\gamma$ in an affine chart of $\PP^{n-1}$. Let $M$ be a clock chart near $p_0$, let
$p_0$ have coordinates $(z_0,P_0)$ and let $E_0=H(p_0)$. By the implicit function theorem there
is a unique analytic function $h(z,E)$, defined near $(z_0,E_0)$, such that
\begin{equation}\label{eq:level}
 H^M\bigl(z,-h(z,E)\bigr)=E,\qquad h(z_0,E_0)=-P_0 .
\end{equation}
Thus $z$ is a coordinate system on each level set near $p_0$, and $(z,E)$ is a coordinate
system on $D$ near $p_0$. For a point $p$ with coordinates $(z,E)$ we define the linear map
\begin{equation}\label{eq:tau}
 \tau=\tau_p:\R^m\to\R^n,\qquad \tau a=\sum_{i=1}^ma_ik_i-(\omega\cdot a)\,k_n .
\end{equation}
Derivatives of $h$ with respect to $z$ are written $h_z$, $h_{zz}$, $h_{zzz}$, or
$h^{(j)}$ for the derivative of order $j$; they are symmetric multilinear forms on $\R^m$.

\begin{lemma}\label{lem:level}
In the above situation the following holds at every point $p$ near $p_0$ with coordinates
$(z,E)$.
\begin{enumerate}[label=\textup{(\alph*)},leftmargin=*]
\item $\tau$ is an isomorphism of\/ $\R^m$ onto $T_p$, and $\partial_{z_i}p=\tau e_i$ along the
level sets. A vector $k=\sum_{i\le m}a_ik_i+a_nk_n$ is resonant at $p$ if and only if
$k=\tau a$.
\item $h_z=\omega$ and $h_E=-1/\nu$.
\item For $a,a'\in\R^m$,
\[
 h_{zz}[a,a']=\frac{\cQ_p(\tau a,\tau a')}{\nu} .
\]
\item $h_{zE}\cdot a=\nu^{-2}\,k_n\cdot H''(p)\,\tau a$ for $a\in\R^m$.
\item For $a,a',a''\in\R^m$,
\[
 \nu\,h_{zzz}[a,a',a'']=D^3H(p)[\tau a,\tau a',\tau a'']
 -h_{zz}[a,a']\,\varrho(a'')-h_{zz}[a',a'']\,\varrho(a)-h_{zz}[a'',a]\,\varrho(a'),
\]
where $\varrho(a)=k_n\cdot H''(p)\,\tau a$.
\end{enumerate}
\end{lemma}

\begin{proof}
(a) We have $g\cdot\tau a=\nu\,\omega\cdot a-(\omega\cdot a)\nu=0$, and $\tau$ is injective
because $k_1,\dots,k_n$ are independent; hence $\tau$ maps onto $T_p$. The vector $k$ is
resonant if and only if $\nu(a\cdot\omega+a_n)=0$, that is, $a_n=-\omega\cdot a$. The formula
for $\partial_{z_i}p$ follows from (b).

(b) Differentiating \eqref{eq:level} with respect to $z_i$ and to $E$ gives
$k_i\cdot g-\nu\,h_{z_i}=0$ and $-\nu\,h_E=1$.

(c), (d) By (b) the point $p(z,E)$ satisfies $\partial_{z_j}p=\tau e_j$ and
$\partial_Ep=k_n/\nu$. Differentiating $\nu h_{z_i}=k_i\cdot g$ along $\tau e_j$ we get
\[
 (k_n\cdot H''\tau e_j)\,\omega_i+\nu\,h_{z_iz_j}=k_i\cdot H''\tau e_j ,
\]
that is, $\nu\,h_{z_iz_j}=(k_i-\omega_ik_n)\cdot H''\tau e_j=\tau e_i\cdot H''\tau e_j$. This
is (c). Differentiating $h_E=-1/\nu$ along $\tau e_j$ gives
$h_{z_jE}=\nu^{-2}\,k_n\cdot H''\tau e_j$, which is (d).

(e) Differentiate the identity $\nu\,h_{zz}[a,a']=H''(p)[\tau a,\tau a']$ along
$\tau a''$. The derivative of $\nu$ is $\varrho(a'')$, and by \eqref{eq:tau} and (b) the
derivative of $\tau a$ is $-h_{zz}[a,a'']\,k_n$. Hence
\[
 \varrho(a'')\,h_{zz}[a,a']+\nu\,h_{zzz}[a,a',a'']
 =D^3H[\tau a,\tau a',\tau a'']-h_{zz}[a,a'']\,\varrho(a')-h_{zz}[a',a'']\,\varrho(a).\qedhere
\]
\end{proof}

By (b) and (c), in the coordinates $z$ on $\Lambda_E$ and $\omega$ on $\PP^{n-1}$ the map
$\gamma|_{\Lambda_E}$ is $z\mapsto h_z(z,E)$, and its derivative is the symmetric matrix
$h_{zz}$. In particular the rank and the signature of $h_{zz}$ do not depend on the clock
chart: they are those of $\cQ_p$.

\subsection{Regular points and non-isotropic directions}\label{ss:regular}

\begin{definition}\label{def:regular}
A point $p\in D$ with $g(p)\ne0$ is a \emph{regular point of the frequency map}, or simply a
\emph{regular point}, if $\cQ_p$ is nondegenerate.
\end{definition}

Near a regular point $p$ the map $\gamma|_{\Lambda_E}$, $E=H(p)$, is a local diffeomorphism,
and $(\omega,E)$ is a local coordinate system on $D$. In a clock chart we put
\[
 B=h_{zz}^{-1}
\]
at regular points; $B$ is a symmetric bilinear form on the space $\R^m$ of variations of
$\omega$, dual to the form $h_{zz}$ on the space of variations of $z$. A vector
$u\in\R^m\setminus\{0\}$ is \emph{non-isotropic} at $p$ if $B(u,u)\ne0$. For two non-isotropic
vectors $u,u'$ we put
\begin{equation}\label{eq:R}
 R(u,u')=\frac{|B(u,u')|}{\sqrt{|B(u,u)\,B(u',u')|}} .
\end{equation}

We shall use the following elementary fact about a nondegenerate symmetric bilinear form $q$
on a finite-dimensional real vector space $\mathsf E$. Let $q^\flat:\mathsf E\to\mathsf E^*$,
$x\mapsto q(x,\cdot)$, and let $q^*$ be the dual form on $\mathsf E^*$, defined by
$q^*(q^\flat x,q^\flat x')=q(x,x')$. For a subspace $\mathsf W\subset\mathsf E$ let
$\mathsf W^\perp$ be its $q$-orthogonal complement and $\mathsf W^\circ\subset\mathsf E^*$ its
annihilator.

\begin{lemma}\label{lem:duality}
The restriction $q|_{\mathsf W}$ is nondegenerate if and only if\/ $q^*|_{\mathsf W^\circ}$ is
nondegenerate. In this case $\mathsf E=\mathsf W\oplus\mathsf W^\perp$, and if\/
$\mathsf E/\mathsf W$ is identified with $\mathsf W^\perp$ and $(\mathsf E/\mathsf W)^*$ with
$\mathsf W^\circ$, then the form on $\mathsf W^\circ$ dual to $q|_{\mathsf W^\perp}$ is
$q^*|_{\mathsf W^\circ}$. In particular
\[
 \det q=\det\bigl(q|_{\mathsf W}\bigr)\cdot\det\bigl(q|_{\mathsf W^\perp}\bigr)
\]
in a basis of\/ $\mathsf E$ composed of bases of\/ $\mathsf W$ and $\mathsf W^\perp$.
\end{lemma}

\begin{proof}
The isomorphism $q^\flat$ maps $\mathsf W^\perp$ onto $\mathsf W^\circ$ and carries
$q|_{\mathsf W^\perp}$ to $q^*|_{\mathsf W^\circ}$. Since $(\mathsf W^\perp)^\perp=\mathsf W$,
each of the forms $q|_{\mathsf W}$ and $q|_{\mathsf W^\perp}$ is nondegenerate if and only if
$\mathsf W\cap\mathsf W^\perp=0$, that is, if and only if
$\mathsf E=\mathsf W\oplus\mathsf W^\perp$. In this case the restriction of $q^\flat x$,
$x\in\mathsf W^\perp$, to $\mathsf W^\perp$ is $q|_{\mathsf W^\perp}(x,\cdot)$, which gives the
statement about the dual form; the formula for the determinant is obvious in the indicated
basis.
\end{proof}

The form $q|_{\mathsf W^\perp}$, transported to $\mathsf E/\mathsf W$, is the \emph{Schur
complement} of $q|_{\mathsf W}$: in a basis whose first vectors span $\mathsf W$, with
$q=\bigl(\begin{smallmatrix}q_{11}&q_{12}\\ q_{21}&q_{22}\end{smallmatrix}\bigr)$, its matrix
is $q_{22}-q_{21}q_{11}^{-1}q_{12}$, and by the lemma the inverse of this matrix is the lower
right block of $q^{-1}$.

\begin{lemma}\label{lem:invariance}
Let $M$ and $\widehat M$ be two clock charts near a regular point $p$, with speeds $\nu$,
$\widehat\nu$ and frequencies $\omega$, $\widehat\omega=\psi(\omega)$, where $\psi$ is the
projective change of coordinates. Let $u,u'\in\R^m$ and
$\widehat u=D\psi\,u$, $\widehat u'=D\psi\,u'$. Then
\[
 \widehat B(\widehat u,\widehat u')=\frac{\nu}{\widehat\nu}\,B(u,u') .
\]
Consequently the property of a direction to be non-isotropic, the sign of $B(u,u)$ and the
number $R(u,u')$ do not depend on the clock chart.
\end{lemma}

\begin{proof}
Let $c=\widehat\tau^{-1}\tau$, an automorphism of $\R^m$. By Lemma~\ref{lem:level}(a) it is the
derivative of the change $z\mapsto\widehat z$ of coordinates on the level set, and by
Lemma~\ref{lem:level}(c)
\[
 h_{zz}=\frac{\widehat\nu}{\nu}\,c^t\,\widehat h_{\widehat z\widehat z}\,c .
\]
Differentiating $\widehat\omega(\widehat z(z))=\psi(\omega(z))$ we get
$\widehat h_{\widehat z\widehat z}\,c=D\psi\,h_{zz}$, hence
$D\psi=\widehat h_{\widehat z\widehat z}\,c\,h_{zz}^{-1}=(\nu/\widehat\nu)\,c^{-t}$ and
\[
 \widehat B(\widehat u,\widehat u')
 =\frac{\nu^2}{\widehat\nu^2}\,u^t\,c^{-1}\,\widehat h_{\widehat z\widehat z}^{-1}\,c^{-t}\,u'
 =\frac{\nu^2}{\widehat\nu^2}\cdot\frac{\widehat\nu}{\nu}\,u^t\,h_{zz}^{-1}\,u'.\qedhere
\]
\end{proof}

\subsection{Rational planes and edges}\label{ss:edges}
A two-dimensional subspace $\Pi\subset\R^n$ is \emph{rational} if it is spanned by vectors
with integer coordinates. Its \emph{resonance module} is
\[
 \Gamma_\Pi=\{k\in\Z^n:\ k\cdot x=0\ \text{for all }x\in\Pi\},
\]
a sublattice of $\Z^n$ of rank $l=n-2$. It is \emph{saturated}: a sublattice
$\Gamma\subset\Z^n$ is called saturated if $\Gamma=(\Gamma\otimes\R)\cap\Z^n$; equivalently, a
basis of $\Gamma$ can be completed to a basis of $\Z^n$. The projective line
$\PP(\Pi)\subset\PP^{n-1}$ is called a \emph{rational line}. If $g(p)\in\Pi$, then all vectors
of $\Pi^\perp=\Gamma_\Pi\otimes\R$ are resonant at $p$, so $\Pi^\perp\subset T_p$.

\begin{definition}\label{def:edge}
Let $\Pi$ be a rational plane.
\begin{enumerate}[label=\textup{(\alph*)},leftmargin=*]
\item The \emph{edge set} of\/ $\Pi$ on the level $E$ is
$\{p\in\Lambda_E:\ g(p)\neq0,\ g(p)\in\Pi\}$.
\item The plane $\Pi$ is \emph{nondegenerate at $p$} if $g(p)\in\Pi\setminus\{0\}$ and the
restriction of $\cQ_p$ to $\Pi^\perp$ is nondegenerate.
\item An integer clock chart $M$ is \emph{adapted to\/ $\Pi$} if its first $l$ rows form a
basis of\/ $\Gamma_\Pi$. In an adapted chart we write $z=(I,J)\in\R^l\times\R$ and call $I$ the
\emph{strong actions} and $J$ the \emph{weak action}.
\end{enumerate}
\end{definition}

\begin{lemma}\label{lem:adapted}
If $g(p)\in\Pi\setminus\{0\}$, there is a clock chart adapted to\/ $\Pi$ near $p$.
\end{lemma}

\begin{proof}
Since $\Gamma_\Pi$ is saturated, a basis $k_1,\dots,k_l$ of $\Gamma_\Pi$ can be completed by
two vectors $k',k''$ to a basis of $\Z^n$. The numbers $k'\cdot g(p)$ and $k''\cdot g(p)$ do not
both vanish, because $g(p)\ne0$ is orthogonal to $k_1,\dots,k_l$. Taking for $k_n$ one of
$\pm k'$, $\pm k''$ with $k_n\cdot g(p)>0$ and for $k_m$ the other vector, we obtain an adapted
clock chart.
\end{proof}

Let $M$ be a clock chart near $p$, and let $\Pi$ be a two-dimensional subspace with
$g(p)\in\Pi$; in this paragraph $\Pi$ need not be rational, and $\Pi^\perp$ denotes its
orthogonal complement. The line $\PP(\Pi)$ is an affine line
in the coordinates $\omega$; let $u\in\R^m\setminus\{0\}$ be its direction. Thus $\Pi$ is
spanned by $g(p)$ and a vector $g'$ with $Mg'=\nu'(\omega+u,1)$, $\nu'\ne0$, and for
$a\in\R^m$
\begin{equation}\label{eq:annihilator}
 g'\cdot\tau a=\nu'\bigl(a\cdot(\omega+u)-\omega\cdot a\bigr)=\nu'\,a\cdot u .
\end{equation}
Hence $\Pi^\perp=\tau\{a\in\R^m:\ a\cdot u=0\}$. By Lemma~\ref{lem:level}(c) and
Lemma~\ref{lem:duality}, applied to $q=h_{zz}$, $\mathsf W=\{a:\ a\cdot u=0\}$ and
$\mathsf W^\circ=\R u$, we obtain:

\begin{lemma}\label{lem:nonisotropic}
Let $p$ be a regular point with $g(p)\in\Pi$, and let $u$ be the direction of the rational
line $\PP(\Pi)$ in a clock chart near $p$. Then $\Pi$ is nondegenerate at $p$ if and only if
$u$ is non-isotropic at $p$.
\end{lemma}

In a clock chart adapted to $\Pi$ the frequencies are $\omega=(h_I,h_J)$, and $g(p)\in\Pi$ if
and only if $h_I=0$: the rational line is the $\omega_J$-axis, $u=e_m$, and
$\Pi^\perp=\tau(\R^l\times\{0\})$. Thus $\Pi$ is nondegenerate at $p$ if and only if the matrix
$h_{II}$ is invertible at $p$.

\begin{lemma}[edges]\label{lem:edge}
Let $\Pi$ be nondegenerate at $p_0$, let $E_0=H(p_0)$, and let $M$ be a clock chart adapted to
$\Pi$ near $p_0$, in which $p_0$ has coordinates $(I_0,J_0,E_0)$.
\begin{enumerate}[label=\textup{(\alph*)},leftmargin=*]
\item There is an analytic function $I_*(J,E)$ near $(J_0,E_0)$ such that, near $p_0$, the edge
set of\/ $\Pi$ on the level $E$ is the curve $\{I=I_*(J,E)\}$, parametrized by $J$. The
function
\[
 \Omega(J,E)=h_J\bigl(I_*(J,E),J,E\bigr)
\]
is called the \emph{weak frequency} of the edge.
\item Put $v=(-h_{II}^{-1}h_{IJ},\,1)\in\R^l\times\R$, evaluated on the curve. Then the tangent
vector of the curve is $\partial_Jp=\tau v$, and
\[
 h_{zz}v=(0,\partial_J\Omega),\qquad
 \partial_J\Omega=h_{JJ}-h_{JI}h_{II}^{-1}h_{IJ}=\frac{\det h_{zz}}{\det h_{II}} .
\]
\item $\partial_J^2\Omega=h_{zzz}[v,v,v]$ and $\partial_E\Omega=v\cdot h_{zE}$.
\end{enumerate}
In particular $\partial_J\Omega\neq0$ exactly at the regular points of the edge, and at these
points $\partial_J\Omega=1/B(e_m,e_m)$.
\end{lemma}

\begin{proof}
(a) The edge set is given by $h_I(I,J,E)=0$, and $h_{II}$ is invertible; apply the implicit
function theorem.

(b) Differentiating $h_I(I_*,J,E)=0$ in $J$ gives $\partial_JI_*=-h_{II}^{-1}h_{IJ}$, so
$\partial_Jz=v$ and $\partial_Jp=\tau v$ by Lemma~\ref{lem:level}(a). The first $l$ components
of $h_{zz}v$ are $h_{II}\partial_JI_*+h_{IJ}=0$, and the last one is
$h_{JI}\partial_JI_*+h_{JJ}=\partial_J\Omega$. The last equality in (b) is the formula for the
determinant of a block matrix with invertible block $h_{II}$. At a regular point
$\partial_J\Omega$ is the Schur complement of $h_{II}$ in $h_{zz}$, so
$\partial_J\Omega=1/B(e_m,e_m)$ by the remark after Lemma~\ref{lem:duality}.

(c) Since $v_m=1$, we have $\partial_J\Omega=v^th_{zz}v$. Differentiating along the curve,
\[
 \partial_J^2\Omega=h_{zzz}[v,v,v]+2\,(h_{zz}v)\cdot\partial_Jv=h_{zzz}[v,v,v],
\]
because $h_{zz}v=(0,\partial_J\Omega)$ and the last component of $\partial_Jv$ is zero. Finally
$\partial_EI_*=-h_{II}^{-1}h_{IE}$, so
$\partial_E\Omega=h_{JE}-h_{JI}h_{II}^{-1}h_{IE}=v\cdot h_{zE}$.
\end{proof}

The number $\partial_J\Omega$ is the \emph{twist} of the edge at the given point: it measures
how the frequency of the weak angle, counted in turns of the clock, varies along the edge. By
Lemma~\ref{lem:invariance} its sign does not depend on the adapted clock chart.

\subsection{Fold points}\label{ss:folds}

\begin{definition}\label{def:fold}
A point $p\in D$ with $g(p)\ne0$ is a \emph{fold point} if
\begin{enumerate}[label=\textup{(\roman*)},leftmargin=*]
\item $\ker\cQ_p$ is one-dimensional, spanned by a vector $k$;
\item $H''(p)k\neq0$, that is, $\mu(k)\neq0$ in \eqref{eq:mu};
\item $D^3H(p)[k,k,k]\neq0$.
\end{enumerate}
The set of fold points is denoted by $\cF$, and $\cF_E=\cF\cap\Lambda_E$.
\end{definition}

\begin{lemma}[folds]\label{lem:fold}
Let $p_0$ be a fold point with kernel vector $k$, and let $E_0=H(p_0)$.
\begin{enumerate}[label=\textup{(\alph*)},leftmargin=*]
\item The matrix $H''(p_0)$ is invertible, and the kernel of the differential
$d\gamma(p_0)$ on $\R^n$ is $\R k$.
\item Near $p_0$ the set of points at which $\cQ$ is degenerate coincides with $\cF$ and is an
analytic hypersurface, and $k\notin T_{p_0}\cF$. Consequently $\cF$ is transversal to the level
sets, $\cF_E$ is a hypersurface in $\Lambda_E$ near $p_0$, and
$T_{p_0}=T_{p_0}\cF_{E_0}\oplus\R k$.
\item The restriction $\gamma|_{\cF}$ is a local diffeomorphism at $p_0$ onto an open subset of
$\PP^{n-1}$. Consequently, for every sufficiently small neighbourhood $U$ of $p_0$ the set
$\gamma(\cF_{E_0}\cap U)$ is a hypersurface in $\PP^{n-1}$ through $\gamma(p_0)$; in a clock
chart its tangent space at $\gamma(p_0)$ is $\{u\in\R^m:\ u\cdot e=0\}$, where $k=\tau e$.
\item Let $\Pi$ be a two-dimensional subspace containing $g(p_0)$, and let $U$ be as in
\textup{(c)}. The following are equivalent: the line $\PP(\Pi)$ is transversal to the
hypersurface $\gamma(\cF_{E_0}\cap U)$ at $\gamma(p_0)$; $k\notin\Pi^\perp$; the restriction
of\/ $\cQ_{p_0}$ to $\Pi^\perp$ is nondegenerate.
\end{enumerate}
\end{lemma}

\begin{proof}
(a) Let $H''x=0$ at $p_0$. Pairing with $k$ and using \eqref{eq:mu} we get
$\mu\,g\cdot x=0$, so $x\in T_{p_0}$. Then $\cQ(x,x')=0$ for all $x'\in T_{p_0}$, so $x=ck$,
and $H''x=c\mu g=0$ gives $c=0$. Thus $H''$ is invertible. The differential of $\gamma$ maps
$x$ to the class of $H''x$ modulo $g$, so its kernel is $\{x:\ H''x\in\R g\}$; since $H''$ is
invertible and $H''k=\mu g$ with $\mu\ne0$, this set is $\R\,H''^{-1}g=\R k$.

(b) Let $M$ be a clock chart near $p_0$ and $k=\tau e$ with $|e|=1$. In the coordinates
$(z,E)$ consider $\delta=\det h_{zz}$. At $p_0$ the matrix $h_{zz}$ has the one-dimensional
kernel $\R e$, so its adjugate is $\alpha\,ee^t$ with $\alpha\ne0$, and
\[
 \partial_e\delta=\operatorname{tr}\bigl(\alpha\,ee^t\,\partial_eh_{zz}\bigr)=\alpha\,h_{zzz}[e,e,e]
 =\frac{\alpha}{\nu}\,D^3H(p_0)[k,k,k]\neq0
\]
by Lemma~\ref{lem:level}(e), in which the terms containing $h_{zz}[e,e]$ vanish. Hence
$\{\delta=0\}$ is an analytic hypersurface near $p_0$ which is not tangent to $\tau e=k$. At
its points the corank of $\cQ$ is exactly one, because it is at most one near $p_0$ by
semicontinuity. Moreover, at these points the vector $\operatorname{adj}(h_{zz})\,e$ lies in
the kernel of $h_{zz}$, because $h_{zz}\operatorname{adj}(h_{zz})=\delta\,\id=0$, and it is
close to $\alpha e\ne0$; hence the kernel of\/ $\cQ$ is spanned by
$\tau\operatorname{adj}(h_{zz})\,e$, a vector which depends continuously on the point and is
equal to $\alpha k$ at $p_0$. Conditions (ii) and (iii) of Definition~\ref{def:fold} are open
in the pair (point, kernel vector) and do not change if the kernel vector is multiplied by a
nonzero number, so all these points are fold points. Since $k\in T_{p_0}$ and
$k\notin T_{p_0}\cF$, the hyperplanes $T_{p_0}$ and $T_{p_0}\cF$ are different, which gives the
remaining assertions.

(c) By (a) and (b) the differential of $\gamma|_\cF$ at $p_0$ is injective, and
$\dim\cF=n-1=\dim\PP^{n-1}$; hence $\gamma$ maps $\cF\cap U$ diffeomorphically onto an open
subset of\/ $\PP^{n-1}$ for every small neighbourhood $U$ of $p_0$. Since $\cF$ is
transversal to $\Lambda_{E_0}$, the set $\cF_{E_0}\cap U$ is a hypersurface of\/ $\cF\cap U$
for small $U$, and so is its image. Since $T_{p_0}=T_{p_0}\cF_{E_0}\oplus\R k$ and $k$ is in the
kernel of $d\gamma$, the images of $T_{p_0}\cF_{E_0}$ and of $T_{p_0}$ under $d\gamma$
coincide; in the chart the latter is the image of $h_{zz}$, which is the orthogonal complement
of its kernel $\R e$.

(d) Choose a clock chart and let $u$ be the direction of $\PP(\Pi)$ in it. By
\eqref{eq:annihilator}, $k=\tau e\in\Pi^\perp$ if and only if $u\cdot e=0$, which by (c) means
that the line is tangent to $\gamma(\cF_{E_0}\cap U)$ at $\gamma(p_0)$. Finally, $\Pi^\perp$ is
a hyperplane in
$T_{p_0}$, and the restriction to a hyperplane of a form with one-dimensional kernel $\R k$ is
nondegenerate if and only if the hyperplane does not contain $k$.
\end{proof}

\begin{lemma}[an edge through a fold]\label{lem:edge-fold}
Let $p_0$ be a fold point, $E_0=H(p_0)$, and let $\Pi$ be a rational plane which is
nondegenerate at $p_0$. In a clock chart adapted to\/ $\Pi$, with the notation of
Lemma~\textup{\ref{lem:edge}}, let $p_0$ correspond to $J=J_0$.
\begin{enumerate}[label=\textup{(\alph*)},leftmargin=*]
\item At $(J_0,E_0)$ the vector $k=\tau v$ spans $\ker\cQ_{p_0}$, and
\[
 \partial_J\Omega=0,\qquad
 \partial_J^2\Omega=\frac{D^3H(p_0)[k,k,k]}{\nu}\neq0 .
\]
\item There is an analytic function $J_f(E)$ near $E_0$ with $J_f(E_0)=J_0$ such that the point
of the edge with $J=J_f(E)$ is its only fold point near $p_0$ on the level $E$. The edge is
transversal to $\cF_E$ at this point, and its twist has opposite signs on the two sides of it.
\item The \emph{fold frequency} $\omega_f(E)=\Omega(J_f(E),E)$ satisfies
\[
 \omega_f'(E_0)=\frac{\mu(k)}{\nu}\neq0 .
\]
\item For $E$ near $E_0$ let $p(E)$ be the point of the edge with $J=J_f(E)$. Then $\Pi$ is
nondegenerate at the fold point $p(E)$, and \textup{(a)} and \textup{(c)} hold at
$(J_f(E),E)$ with $p(E)$ in place of $p_0$: the vector $k(E)=\tau v$ spans
$\ker\cQ_{p(E)}$, and
\[
 \partial_J\Omega=0,\qquad
 \partial_J^2\Omega=\frac{D^3H(p(E))[k(E),k(E),k(E)]}{\nu}\neq0,\qquad
 \omega_f'(E)=\frac{\mu(k(E))}{\nu}\neq0 ,
\]
where the derivatives of\/ $\Omega$ are taken at $(J_f(E),E)$ and $\nu$ is evaluated at
$p(E)$.
\end{enumerate}
\end{lemma}

\begin{proof}
(a) By Lemma~\ref{lem:edge}(b), $\partial_J\Omega=\det h_{zz}/\det h_{II}=0$ and $h_{zz}v=0$
at $p_0$, so $k=\tau v$ spans the kernel. The formula for $\partial_J^2\Omega$ follows from
Lemma~\ref{lem:edge}(c) and Lemma~\ref{lem:level}(e).

(b) The function $\partial_J\Omega(J,E)$ has a simple zero in $J$ at $(J_0,E_0)$; the implicit
function theorem gives $J_f$. A point of the edge is a regular point if
$\partial_J\Omega\ne0$ and a fold point if $\partial_J\Omega=0$, by Lemma~\ref{lem:fold}(b).
The tangent vector $\tau v=k$ of the edge is not tangent to $\cF$.

(c) Since $\partial_J\Omega=0$ at the fold point, $\omega_f'=\partial_E\Omega=v\cdot h_{zE}$,
and by Lemma~\ref{lem:level}(d) and \eqref{eq:mu}
\[
 v\cdot h_{zE}=\frac{k_n\cdot H''k}{\nu^2}=\frac{\mu\,k_n\cdot g}{\nu^2}=\frac{\mu}{\nu}.
\]

(d) By (b) the point $p(E)$ is a fold point, and $\Pi$ is nondegenerate at it, because $h_{II}$
is invertible near $p_0$. The proofs of (a) and (c) use only that the point is a fold point
at which $\Pi$ is nondegenerate and that $\partial_J\Omega$ vanishes there; since
$\partial_J\Omega(J_f(E),E)=0$, they apply at $p(E)$ without change. In particular
$\omega_f'(E)=\partial_E\Omega(J_f(E),E)=\mu(k(E))/\nu$, and $\mu(k(E))\ne0$ because
$p(E)$ is a fold point with kernel vector $k(E)$.
\end{proof}

Thus, when an edge passes through a fold point, its weak frequency reaches a nondegenerate
extremum $\omega_f(E)$ and turns back, while the edge itself crosses from one side of the fold
hypersurface to the other \textup{(}Figure~\ref{fig:fold-edge}\textup{)}. The value of the extremum moves with the energy at a nonzero speed.

\input{figures/fig-fold-edge}

\subsection{Walls}\label{ss:walls}
For $k\in\R^n\setminus\{0\}$ the set
\[
 W_k=\{p\in D:\ g(p)\ne0,\ k\cdot g(p)=0\}
\]
is called the \emph{wall} of $k$. At the points of $W_k$ the vector $k$ is resonant, and
$W_k$ is the preimage under $\gamma$ of a projective hyperplane. Hence near a regular point
$W_k\cap\Lambda_E$ is an analytic hypersurface in $\Lambda_E$. A \emph{wall chart} for $k$
near a regular point $p_0\in W_k$ is a clock chart whose first row is $k_1=k$. In a wall chart
we write
\[
 \omega=(\xi,y)\in\R\times\R^l ,
\]
so that $W_k=\{\xi=0\}$ and, on the wall, $\tau e_1=k$. If
\[
 A:=h_{zz}[e_1,e_1]\neq0
\]
(on the wall this means $\cQ_p(k,k)\ne0$), we write
\begin{equation}\label{eq:wall-block}
 h_{zz}=\begin{pmatrix}A&A\chi^t\\ A\chi&S+A\chi\chi^t\end{pmatrix},
\end{equation}
which defines the \emph{mixing vector} $\chi\in\R^l$ and the symmetric $l\times l$ matrix $S$,
the Schur complement of $A$. Thus
$h_{zz}[a,a]=A\,(a_1+\chi\cdot a')^2+S[a',a']$ for $a=(a_1,a')\in\R\times\R^l$.

\begin{lemma}\label{lem:wall-block}
At a regular point where $A\ne0$ we have $\det h_{zz}=A\det S$, the matrix $S$ is invertible,
and for $w,w'\in\R^l$
\[
 B\bigl((1,\chi),(1,\chi)\bigr)=\frac1A,\qquad B\bigl((1,\chi),(0,w)\bigr)=0,\qquad
 B\bigl((0,w),(0,w')\bigr)=w^tS^{-1}w',
\]
\[
 h_{zz}^{-1}(0,w)=\bigl(-\chi\cdot S^{-1}w,\ S^{-1}w\bigr).
\]
\end{lemma}

\begin{proof}
With $\Theta=\bigl(\begin{smallmatrix}1&0\\ \chi&\id\end{smallmatrix}\bigr)$ we have
$h_{zz}=\Theta\,\mathrm{diag}(A,S)\,\Theta^t$, hence
$B=\Theta^{-t}\,\mathrm{diag}(A^{-1},S^{-1})\,\Theta^{-1}$ with
$\Theta^{-1}=\bigl(\begin{smallmatrix}1&0\\ -\chi&\id\end{smallmatrix}\bigr)$. Since
$\Theta^{-1}(1,\chi)=(1,0)$ and $\Theta^{-1}(0,w)=(0,w)$, all the formulas follow.
\end{proof}

In particular the direction $(1,\chi)$ is non-isotropic and $B$-orthogonal to the wall.

\subsection{Change of the clock along an edge}\label{ss:clock-change}
Let $M$ and $\widehat M$ be two clock charts adapted to the same rational plane $\Pi$, with
the same first $l$ rows. Then
\begin{equation}\label{eq:clock-matrix}
 \begin{pmatrix}\widehat k_m\\ \widehat k_n\end{pmatrix}
 \equiv\begin{pmatrix}c_{11}&c_{12}\\ c_{21}&c_{22}\end{pmatrix}
  \begin{pmatrix}k_m\\ k_n\end{pmatrix}\pmod{\Gamma_\Pi},\qquad
 c_{11}c_{22}-c_{12}c_{21}=\pm1 ,
\end{equation}
with integers $c_{ij}$.

\begin{lemma}\label{lem:clock-change}
In this situation, at the points of the edge of\/ $\Pi$ which are nondegenerate for $\Pi$ and
lie in the common domain of the two charts,
\[
 \widehat\nu=\nu\,(c_{21}\Omega+c_{22}),\qquad
 \widehat\Omega=\frac{c_{11}\Omega+c_{12}}{c_{21}\Omega+c_{22}},
\]
\[
 \frac{\partial\widehat J}{\partial J}=\frac{c_{21}\Omega+c_{22}}{c_{11}c_{22}-c_{12}c_{21}},\qquad
 \frac{\partial\widehat\Omega}{\partial\widehat J}
 =\frac{1}{(c_{21}\Omega+c_{22})^3}\,\frac{\partial\Omega}{\partial J},
\]
where the derivatives are taken along the edge on a fixed level. In particular
$c_{21}\Omega+c_{22}>0$.
\end{lemma}

\begin{proof}
On the edge $g$ is orthogonal to $\Gamma_\Pi$, so \eqref{eq:clock-matrix} gives
$\widehat k_n\cdot g=c_{21}\,k_m\cdot g+c_{22}\,k_n\cdot g=\nu(c_{21}\Omega+c_{22})$
and similarly $\widehat k_m\cdot g=\nu(c_{11}\Omega+c_{12})$. This proves the first two
formulas, and $c_{21}\Omega+c_{22}=\widehat\nu/\nu>0$. Differentiating,
$\partial\widehat\Omega/\partial\Omega=(c_{11}c_{22}-c_{12}c_{21})/(c_{21}\Omega+c_{22})^2$.

Let $\epsilon_c=c_{11}c_{22}-c_{12}c_{21}=\pm1$. Comparing the two expressions of $p$ modulo
the span of\/ $\Gamma_\Pi$ we find $J=c_{11}\widehat J+c_{21}\widehat P$ and
$P=c_{12}\widehat J+c_{22}\widehat P$, hence $\epsilon_c\,\widehat J=c_{22}J-c_{21}P$. Along
the edge on a fixed level $P=-h$ and $\partial_JP=-h_I\partial_JI_*-h_J=-\Omega$, so
$\epsilon_c\,\partial\widehat J/\partial J=c_{22}+c_{21}\Omega$. The last formula follows from
the chain rule and $\epsilon_c^2=1$.
\end{proof}

\section{The class of integrable parts}\label{sec:class}

In this section we define the class $\fH\subset\Xz$ of Theorems~\ref{thm:A}--\ref{thm:C} and
prove that it is open and dense. The class is given by four conditions on the jets of $H$ at
the points of $\overline D$ and on its values at the critical points: a Morse condition with
distinct critical values, the absence of directions along which $H$ is
flat to a high order, a transversality condition on the $3$-jet which makes the degeneracies of
the frequency map as simple as possible, and a condition of higher order on the ``mixing'' of a
resonance with the remaining frequencies. The last condition is imposed simultaneously in all
linear coordinate systems; this is essential, because the integer coordinate systems used
later are not known in advance and are unbounded, and a countable intersection of open dense
conditions would not give an open set.

\subsection{Jets}\label{ss:jets}
Let $\Sym^j$ be the space of symmetric $j$-linear forms on $\R^n$, and for $r\ge0$ let
\[
 J^r=\bigoplus_{j=0}^r\Sym^j
\]
be the space of \emph{$r$-jets}. An element $\eta=(\eta_0,\dots,\eta_r)$ is identified with the
polynomial $\eta(x)=\sum_j\eta_j[x,\dots,x]/j!$ of degree at most $r$. For a function $H$
which is real-analytic near $p$ its $r$-jet at $p$ is
\[
 j^r_pH=\bigl(H(p),DH(p),\dots,D^rH(p)\bigr)\in J^r ,
\]
so that $j^r_0\eta=\eta$ for $\eta\in J^r$. We put $g(\eta)=\eta_1$, regarded as a vector.

Let $D'=\{p\in\R^n:\ \dist(p,\overline D)<d_0\}$. Then $D'\subset\DC$, every $H\in\Xz$ is
real-analytic on $D'$, and $j^rH:D'\to J^r$ is an analytic map. By the Cauchy estimates of
Lemma~\ref{lem:spaces}(c), for every $r$ there is a constant $C_r$ such that for all
$H\in\Xz$ and $p\in\overline D$
\begin{equation}\label{eq:jet-bound}
 |j^r_pH|+\|D(j^rH)(p)\|\le C_r\|H\| ,
\end{equation}
where $D(j^rH)(p):\R^n\to J^r$ is the derivative with respect to $p$ and the norms on the
finite-dimensional spaces are fixed arbitrarily. The space $\Pol_r$ of real polynomials of
degree at most $r$ is a finite-dimensional subspace of $\Xz$, and for every $p$ the map
$\Pol_r\to J^r$, $f\mapsto j^r_pf$, is a linear isomorphism.

The notions of Section~\ref{sec:frequency} at a point $p$ depend only on finite jets of $H$ at
$p$. A jet $\eta\in J^r$, $r\ge2$, with $g(\eta)\ne0$ is called \emph{regular} if the origin is
a regular point of the polynomial $\eta$; for $r\ge3$ it is called a \emph{fold jet} if the
origin is a fold point of $\eta$. Thus $p$ is a regular point (a fold point) of $H$ if and only
if $j^2_pH$ is regular ($j^3_pH$ is a fold jet).

\subsection{Degenerate $3$-jets}\label{ss:sigma}
Let $\Sigma\subset J^3$ be the set of $3$-jets which are neither regular nor fold jets. It
contains all jets with $g(\eta)=0$. We put $\Sigma_0=\Sigma\cap\{g\ne0\}$.

The facts about semialgebraic sets used below are collected in Appendix~\ref{app:semialg}.

\begin{lemma}\label{lem:sigma}
\begin{enumerate}[label=\textup{(\alph*)},leftmargin=*]
\item $\Sigma$ is a closed semialgebraic subset of $J^3$.
\item $\dim\Sigma_0\le\dim J^3-2$.
\end{enumerate}
\end{lemma}

\begin{proof}
For $\eta\in J^3$ write $g=\eta_1$, $H''=\eta_2$, and let $T=g^\perp$ and $\cQ=H''|_T$ if
$g\ne0$.

(a) The jet $\eta$ with $g\ne0$ belongs to $\Sigma_0$ if and only if there is a unit vector $k$
with
\[
 k\cdot g=0,\qquad H''k\in\R g ,
\]
and at least one of the following holds: $H''k=0$; $\eta_3[k,k,k]=0$; there is a unit vector
$k'$ orthogonal to $k$ with $k'\cdot g=0$ and $H''k'\in\R g$. Indeed, the displayed conditions
say that $k\in\ker\cQ$, and the three alternatives say that condition (ii) or (iii) of
Definition~\ref{def:fold} fails for $k$ or that the kernel has dimension at least two. The
relation $H''k\in\R g$ is the vanishing of the $2\times2$ minors of the matrix $(H''k,g)$.
Hence $\Sigma_0$ is the projection of a semialgebraic subset of $J^3\times\R^n\times\R^n$ and
is semialgebraic, and so is $\Sigma=\Sigma_0\cup\{g=0\}$.

Let $\eta^{(j)}\to\eta$ with $\eta^{(j)}\in\Sigma$. If $g(\eta)=0$, then $\eta\in\Sigma$.
Otherwise $\cQ(\eta^{(j)})$ is degenerate for large $j$, so $\cQ(\eta)$ is degenerate and
$\eta$ is not regular. Suppose that $\eta$ is a fold jet with kernel vector $k$, $|k|=1$. The
rank of $\cQ$ is lower semicontinuous, so the kernel of $\cQ(\eta^{(j)})$ is one-dimensional
for large $j$; let $k^{(j)}$ be a unit vector spanning it. Every limit point of the sequence
$k^{(j)}$ is a unit vector in $\ker\cQ(\eta)$, that is, $\pm k$. Conditions (ii) and (iii) of
Definition~\ref{def:fold} are open and do not change when $k$ is replaced by $-k$; hence they
hold for $\eta^{(j)}$ and $k^{(j)}$ when $j$ is large, so $\eta^{(j)}$ is a fold jet, a
contradiction. Thus $\eta\in\Sigma$.

(b) By the proof of (a), $\Sigma_0$ is contained in the union of the images of the three sets
\begin{align*}
 \widetilde A_1&=\{(\eta,k):\ g\ne0,\ |k|=1,\ k\cdot g=0,\ H''k=0\},\\
 \widetilde A_2&=\{(\eta,k):\ g\ne0,\ |k|=1,\ k\cdot g=0,\ H''k\in\R g,\ \eta_3[k,k,k]=0\},\\
 \widetilde A_3&=\{(\eta,k,k'):\ g\ne0,\ |k|=|k'|=1,\ k\cdot k'=0,\ k\cdot g=k'\cdot g=0,\
 H''k\in\R g,\ H''k'\in\R g\}
\end{align*}
under the projections to $J^3$. Each of them is a semialgebraic set and a smooth manifold: it
is a vector bundle over the manifold of the admissible pairs $(g,k)$, respectively triples
$(g,k,k')$, with fibre a linear subspace of the space of $(\eta_0,H'',\eta_3)$. The base has
dimension $2n-2$ for $\widetilde A_1,\widetilde A_2$ and $3n-5$ for $\widetilde A_3$. For
$k\ne0$ the map $H''\mapsto H''k$ maps $\Sym^2$ onto $\R^n$, so the condition $H''k=0$ has
codimension $n$ and the condition $H''k\in\R g$ has codimension $n-1$. The condition
$\eta_3[k,k,k]=0$ has codimension one in $\Sym^3$. For orthonormal $k,k'\in g^\perp$ the map
\[
 \Sym^2\ni H''\longmapsto(H''k\bmod g,\ H''k'\bmod g)\in(\R^n/\R g)^2
\]
has as its image the hyperplane $\{(x,x'):\ k'\cdot x=k\cdot x'\}$, so the two conditions
$H''k,H''k'\in\R g$ together have codimension $2n-3$. Since
$\dim J^3=1+n+\dim\Sym^2+\dim\Sym^3$, we obtain
\begin{align*}
 \dim\widetilde A_1&=(2n-2)+\dim J^3-n-n=\dim J^3-2,\\
 \dim\widetilde A_2&=(2n-2)+\dim J^3-n-(n-1)-1=\dim J^3-2,\\
 \dim\widetilde A_3&=(3n-5)+\dim J^3-n-(2n-3)=\dim J^3-2 .
\end{align*}
The dimension of a semialgebraic set does not increase under projection
(Proposition~\ref{prop:semialg}).
\end{proof}

\begin{lemma}\label{lem:strata}
There is a partition of\/ $\Sigma$ into finitely many semialgebraic sets
$\Sigma_1,\dots,\Sigma_N$, called \emph{strata}, with the following properties.
\begin{enumerate}[label=\textup{(\alph*)},leftmargin=*]
\item Each stratum is a submanifold of $J^3$ of class $C^n$ and is contained either in
$\Sigma_0$ or in $\{g=0\}$. The strata contained in $\Sigma_0$ have codimension at least two,
and the strata contained in $\{g=0\}$ have codimension at least $n$.
\item \textup{(Whitney's condition (a).)} If a sequence of points $\eta^{(j)}$ of a stratum
$\Sigma_i$ converges to a point $\eta$ of a stratum $\Sigma_{i'}$ and the tangent spaces
$T_{\eta^{(j)}}\Sigma_i$ converge to a subspace $\vartheta\subset J^3$, then
$T_\eta\Sigma_{i'}\subset\vartheta$.
\end{enumerate}
\end{lemma}

\begin{proof}
Apply Theorem~\ref{thm:whitney} to the semialgebraic sets $\Sigma_0$ and $\{g=0\}$ in the space
$J^3$, with smoothness $C^n$, and take the strata contained in $\Sigma$. The bounds for the
codimension follow from Lemma~\ref{lem:sigma}(b) and from $\codim\{g=0\}=n$.
\end{proof}

We fix such a partition once and for all; it depends only on $n$.

\subsection{The mixing functions}\label{ss:mixing}
Let $H$ be real-analytic near $p_0$, let $p_0$ be a regular point, $E_0=H(p_0)$, and let
$M\in GL(n,\R)$ be a clock chart near $p_0$ with $A=h_{zz}[e_1,e_1]\ne0$ at $p_0$. As in
Section~\ref{ss:walls} we write $\omega=(\xi,y)\in\R\times\R^l$ for the frequencies and
$\chi$ for the mixing vector defined by \eqref{eq:wall-block}. On the level $\Lambda_{E_0}$
near $p_0$ the frequencies are coordinates, and $\chi$ becomes a function of $(\xi,y)$. Let
$(\xi_0,y_0)$ be the frequencies of $p_0$. For $v,w\in\R^l\setminus\{0\}$ the \emph{mixing
function} is
\[
 c_{v,w}(t)=v\cdot\chi(\xi_0,\,y_0+tw)\qquad(|t|\ \text{small}),
\]
and we put
\[
 \beta_s=\beta_s(H,p_0;M,v,w)=\frac{d^s}{dt^s}\Big|_{t=0}c_{v,w}(t)\qquad(s\ge1).
\]

\begin{lemma}\label{lem:symbol}
For every $s\ge1$,
\begin{equation}\label{eq:symbol}
 \beta_s=\frac{1}{A\,\nu}\,D^{s+2}H(p_0)\bigl[\tau e_1,\ \tau(\bar v-c\,e_1),\ \tau u,\dots,\tau u\bigr]
 +\rho_s ,
\end{equation}
where $\bar v=(0,v)\in\R\times\R^l$, $c=v\cdot\chi$, $u=h_{zz}^{-1}(0,w)$, all the quantities being
evaluated at $p_0$, the vector $\tau u$ is repeated $s$ times, and $\rho_s$ is a rational
function of\/ $j^{s+1}_{p_0}H$, $M$, $v$ and $w$ whose denominator is a product of powers of\/
$\nu$, $A$ and $\det h_{zz}$. The vectors $\tau e_1$, $\tau(\bar v-ce_1)$ and $\tau u$ are different
from zero.
\end{lemma}

\begin{proof}
\emph{Step 1.} We claim that for $j\ge2$ and $a_1,\dots,a_j\in\R^m$
\begin{equation}\label{eq:h-top}
 h^{(j)}[a_1,\dots,a_j]=\frac1\nu\,D^jH(p)[\tau a_1,\dots,\tau a_j]+F_j ,
\end{equation}
where $F_j$ is a polynomial in $\nu^{-1}$, in the $a_i$ and in the partial derivatives of
$H^M$ of orders $1,\dots,j-1$ at the point. Put $\phi(z)=(z,-h(z,E))$ and differentiate the
identity $H^M(\phi(z))=E$ in the directions $a_1,\dots,a_j$. By the formula for the derivatives
of a composition the result is the sum, over all partitions of $\{1,\dots,j\}$ into blocks, of
the derivative of $H^M$ of order equal to the number of blocks, evaluated at the derivatives of
$\phi$ in the directions of the blocks. The partition into $j$ singletons gives
$D^jH^M[\phi'a_1,\dots,\phi'a_j]=D^jH(p)[\tau a_1,\dots,\tau a_j]$, since
$\phi'a=(a,-\omega\cdot a)$ corresponds to the vector $\tau a$. The partition with one block
gives $\partial_PH^M\cdot(-h^{(j)}[a_1,\dots,a_j])=-\nu\,h^{(j)}[a_1,\dots,a_j]$. All the other
terms contain derivatives of $H^M$ of orders between $2$ and $j-1$ and derivatives of $h$ of
orders at most $j-1$. The claim follows by induction on $j$.

\emph{Step 2.} On the level $E_0$ near $z_0$ consider the functions $A(z)=h_{zz}[e_1,e_1]$ and
$c(z)=h_{zz}[\bar v,e_1]/A(z)=v\cdot\chi$, and the vector field $U(z)=h_{zz}(z)^{-1}(0,w)$. Since
$\omega=h_z$, the derivative of $\omega$ along $U$ is $h_{zz}U=(0,w)$: in the coordinates
$\omega$ the field $U$ is constant and equal to $(0,w)$. Therefore $\beta_s=(U^sc)(z_0)$, where
$U^s$ denotes the $s$-fold derivative along $U$. We claim that
\begin{equation}\label{eq:U-top}
 U^sc=\frac1A\,h^{(s+2)}[e_1,\ \bar v-c\,e_1,\ U,\dots,U]+G_s ,
\end{equation}
where $G_s$ is a polynomial in $A^{-1}$, $(\det h_{zz})^{-1}$, $v$, $w$ and the derivatives of
$h$ of orders $2,\dots,s+1$. For $s=1$,
\[
 Uc=\frac{h_{zzz}[\bar v,e_1,U]}{A}-\frac{h_{zz}[\bar v,e_1]\,h_{zzz}[e_1,e_1,U]}{A^2}
 =\frac1A\,h_{zzz}[e_1,\bar v-c\,e_1,U],
\]
so $G_1=0$. If \eqref{eq:U-top} holds for some $s\ge1$, we differentiate it along $U$. When the
derivative falls on $h^{(s+2)}$ we obtain the leading term of $U^{s+1}c$. When it falls on
$A^{-1}$, on $c$ or on one of the arguments $U$, we obtain terms which contain $h^{(s+2)}$, the
third derivative $h_{zzz}$ and $h_{zz}^{-1}$; and the derivative of $G_s$ contains derivatives
of $h$ of orders at most $s+2$. This proves \eqref{eq:U-top} for $s+1$.

\emph{Step 3.} Substituting \eqref{eq:h-top} into \eqref{eq:U-top} at $z_0$ we obtain
\eqref{eq:symbol}: the derivatives of $h$ of orders at most $s+1$ are expressed through the
derivatives of $H$ of orders at most $s+1$, and $h^{(s+2)}$ contributes the leading term and
the term $F_{s+2}$, which also depends only on $j^{s+1}_{p_0}H$. The quantities $\nu$,
$\omega$, $\tau$, $h_{zz}$, $A$, $c$ and $u$ are rational functions of $j^2_{p_0}H$, $M$, $v$,
$w$ with denominators of the indicated form. Finally $\tau$ is injective, $e_1\ne0$,
$\bar v-ce_1=(-c,v)\ne0$ because $v\ne0$, and $u\ne0$ because $w\ne0$.
\end{proof}

In particular $\beta_s$ depends only on $j^{s+2}_{p_0}H$ and on $(M,v,w)$. For $r\ge2$ let
$\cW_r$ be the set of quadruples
\[
 (\eta,M,v,w)\in J^r\times GL(n,\R)\times(\R^l\setminus\{0\})\times(\R^l\setminus\{0\})
\]
such that, for the polynomial $\eta$ at the point $p_0=0$: the matrix $M$ is a clock chart,
that is, $k_n\cdot g(\eta)>0$; the origin is a regular point; and $A\ne0$. This is an open
semialgebraic set, and for $1\le s\le r-2$ the function
$(\eta,M,v,w)\mapsto\beta_s(\eta,0;M,v,w)$ is a rational function which is regular on $\cW_r$;
we denote it again by $\beta_s$. If $H$, $p_0$ and $M$ are as above, then
$(j^r_{p_0}H,M,v,w)\in\cW_r$ and
\begin{equation}\label{eq:beta-jet}
 \beta_s(H,p_0;M,v,w)=\beta_s(j^r_{p_0}H,M,v,w)\qquad(1\le s\le r-2).
\end{equation}

We put
\[
 r_0=n^2+3n
\]
and
\[
 \Phi=\bigl\{(\eta,M,v,w)\in\cW_{r_0}:\ \beta_s(\eta,M,v,w)=0\ \text{for }2\le s\le r_0-2\bigr\}.
\]
Let $\Smix\subset J^{r_0}$ be the closure of the image of\/ $\Phi$ under the projection
$(\eta,M,v,w)\mapsto\eta$.

\begin{lemma}\label{lem:smix}
$\Smix$ is a closed semialgebraic subset of $J^{r_0}$ and
$\dim\Smix\le\dim J^{r_0}-n-1$.
\end{lemma}

\begin{proof}
We show that the map
$\Psi=(\beta_2,\dots,\beta_{r_0-2}):\cW_{r_0}\to\R^{r_0-3}$ is a submersion. Fix a point
$(\eta,M,v,w)\in\cW_{r_0}$ and let $x_1=\tau e_1$, $x_2=\tau(\bar v-ce_1)$, $x_3=\tau u$ be the
three nonzero vectors of Lemma~\ref{lem:symbol}. Choose a linear form $\lambda$ on $\R^n$
which does not vanish at $x_1,x_2,x_3$, and for $2\le s\le r_0-2$ let $\zeta_s\in J^{r_0}$ be
the jet whose only nonzero component is
$(\zeta_s)_{s+2}[x,\dots,x]=\lambda(x)^{s+2}$. Since $s+2\ge4$, adding a multiple of
$\zeta_s$ to $\eta$ does not change the $2$-jet, hence does not change $\nu$, $A$, $c$,
$\tau$, $u$ and the vectors $x_i$. By Lemma~\ref{lem:symbol} the derivative of $\beta_{s'}$ in
the direction $\zeta_s$ is zero for $s'<s$ and is equal to
\[
 \frac{\lambda(x_1)\,\lambda(x_2)\,\lambda(x_3)^s}{A\,\nu}\neq0
\]
for $s'=s$. Thus the matrix of the derivatives of $\beta_{s'}$ in the directions $\zeta_s$ is
triangular with nonzero diagonal, and $D\Psi$ is surjective.

Consequently $\Phi=\Psi^{-1}(0)$ is either empty or an analytic submanifold of $\cW_{r_0}$ of
codimension $r_0-3$, that is, of dimension
\[
 \dim J^{r_0}+n^2+2(n-2)-(n^2+3n-3)=\dim J^{r_0}-n-1 .
\]
It is semialgebraic, being the zero set of rational functions which are regular on the
semialgebraic open set $\cW_{r_0}$. By Proposition~\ref{prop:semialg} its projection to
$J^{r_0}$ is semialgebraic of dimension at most $\dim J^{r_0}-n-1$, and the closure of the
projection is semialgebraic of the same dimension.
\end{proof}

\subsection{The class \texorpdfstring{$\fH$}{H} and the main result}\label{ss:class-def}

\begin{definition}\label{def:class}
The class $\fH$ is the set of all $H\in\Xz$ with the following four properties.
\begin{enumerate}[label=\textup{(H\arabic*)},leftmargin=*]
\item\label{H1} All critical points of $H$ in $\overline D$ are nondegenerate, and $H$ takes
different values at different critical points lying in $\overline D$.
\item\label{H2} There is no pair $(p,x)$ with $p\in\overline D$, $x\in\R^n$, $|x|=1$, such that
$D^jH(p)[x,\dots,x]=0$ for all $j$ with $2\le j\le2n+1$.
\item\label{H3} The map $j^3H:D'\to J^3$ is transversal to the strata of\/ $\Sigma$ at every
point of\/ $\overline D$: if $p\in\overline D$ and $j^3_pH$ belongs to a stratum $\Sigma_i$,
then
\[
 D(j^3H)(p)\,\R^n+T_{j^3_pH}\Sigma_i=J^3 .
\]
\item\label{H4} $j^{r_0}_pH\notin\Smix$ for every $p\in\overline D$.
\end{enumerate}
\end{definition}

\begin{theorem}\label{thm:class}
The class $\fH$ is open and dense in $\Xz$.
\end{theorem}

\begin{remark}\label{rem:class}
\begin{enumerate}[label=\textup{(\arabic*)},leftmargin=*]
\item The image of $D(j^3H)(p)$ has dimension at most $n$. Hence \ref{H3} means that $j^3H$
does not meet on $\overline D$ the strata of codimension greater than $n$ and is transversal
to the others. At a critical point $p$ the jet $j^3_pH$ lies in a stratum contained in
$\{g=0\}$; transversality then requires that this stratum be open in $\{g=0\}$ and that
$H''(p)$ be invertible. Thus the first part of~\ref{H1} is contained in~\ref{H3}, which in
addition excludes a nowhere dense semialgebraic set of $3$-jets at the critical points.
\item The strata were chosen in Lemma~\ref{lem:strata} with some arbitrariness, and the class
$\fH$ depends on this choice. Any choice leads to a class with the properties used in this
paper.
\item The conditions do not involve $\sigma$ and $R$. They are imposed on the compact set
$\overline D$, although the consequences will be used in $D$ only; this makes the class open.
\end{enumerate}
\end{remark}

\subsection{Proof of Theorem~\ref{thm:class}}\label{ss:class-proof}
Let $\fH_i$ be the set of all $H\in\Xz$ satisfying (H$i$), $i=1,\dots,4$. We show that each
$\fH_i$ is open and dense; then so is $\fH=\fH_1\cap\dots\cap\fH_4$.

\subsubsection*{Openness}
Let $H\in\Xz$ and let $H_j\to H$ in $\Xz$. By \eqref{eq:jet-bound} the jets of every order of
$H_j$ and their first derivatives converge to those of $H$ uniformly on $\overline D$; by the
Cauchy estimates the derivatives of every order also converge uniformly on the compact
subsets of $D'$.

\emph{\ref{H1}.} Let $H\in\fH_1$ and suppose that $H_j\notin\fH_1$ for all $j$. If $H_j$ has a
degenerate critical point $p_j\in\overline D$, then a limit point of the sequence $p_j$ is a
degenerate critical point of $H$ in $\overline D$, which is impossible. Otherwise $H_j$ has
two different critical points $p_j,p'_j\in\overline D$ with $H_j(p_j)=H_j(p'_j)$; passing to
a subsequence, $p_j\to p$ and $p'_j\to p'$, where $p,p'\in\overline D$ are critical points of
$H$ with $H(p)=H(p')$. Hence $p=p'$. Let $\rho\in(0,d_0)$ be so small that
$\|H''(q)-H''(p)\|\le\frac13\|H''(p)^{-1}\|^{-1}$ for $|q-p|\le\rho$. For large $j$ the same
holds for $H_j''(q)$ with $\frac12$ in place of $\frac13$, and then for $q,q'$ in the ball
$|q-p|\le\rho$
\[
 |\nabla H_j(q)-\nabla H_j(q')|\ge\tfrac12\|H''(p)^{-1}\|^{-1}|q-q'| ,
\]
so this ball contains at most one critical point of $H_j$. This contradicts
$p_j\ne p'_j$, $p_j,p'_j\to p$.

\emph{\ref{H2}.} If $H\in\fH_2$, the continuous function
$\sum_{j=2}^{2n+1}\bigl(D^jH(p)[x,\dots,x]\bigr)^2$ is positive on the compact set
$\overline D\times S^{n-1}$, hence bounded from below by a positive constant, and by
\eqref{eq:jet-bound} it remains positive for all functions sufficiently close to $H$.

\emph{\ref{H3}.} This follows from Lemma~\ref{lem:open-transversal}, applied to the closed set
$\Sigma$ with its strata, the compact set $\overline D\subset D'$ and the maps
$j^3H_j\to j^3H$.

\emph{\ref{H4}.} If $H\in\fH_4$, the compact set $j^{r_0}H(\overline D)$ is at a positive
distance from the closed set $\Smix$, and by \eqref{eq:jet-bound} the same is true for all
functions sufficiently close to $H$.

\subsubsection*{Density}
Let $H\in\Xz$. We show that for $i=1,\dots,4$ there are polynomials $f$ of arbitrarily small
norm with $H+f\in\fH_i$.

\emph{\ref{H3}.} The map
\[
 F:D'\times\Pol_3\to J^3,\qquad F(p,f)=j^3_p(H+f),
\]
is analytic and is a submersion, because already $f\mapsto j^3_pf$ is an isomorphism. The
strata $\Sigma_i$ are of class $C^n$ and of codimension at least two. By
Lemma~\ref{lem:param-transversal}, for almost every $f\in\Pol_3$ the map $j^3(H+f)$ is
transversal to all the strata on $D'\supset\overline D$.

\emph{\ref{H4}.} By Theorem~\ref{thm:whitney} and Lemma~\ref{lem:smix} the set $\Smix$ is a
finite union of submanifolds of $J^{r_0}$ of class $C^1$ and of codimension at least $n+1$.
Applying Lemma~\ref{lem:param-transversal} to the submersion
$D'\times\Pol_{r_0}\to J^{r_0}$, $(p,f)\mapsto j^{r_0}_p(H+f)$, and to each of these
submanifolds, we see that for almost every $f\in\Pol_{r_0}$ the image $j^{r_0}(H+f)(D')$ does
not meet $\Smix$.

\emph{\ref{H2}.} Consider the analytic map
\[
 D'\times S^{n-1}\times\Pol_{2n+1}\to\R^{2n},\qquad
 (p,x,f)\mapsto\bigl(D^j(H+f)(p)[x,\dots,x]\bigr)_{2\le j\le2n+1}.
\]
It is a submersion: for fixed $(p,x)$ and $f(q)=\sum_jc_j\,(x\cdot(q-p))^j/j!$ we have
$D^jf(p)[x,\dots,x]=c_j$. Hence the preimage of the origin is a submanifold of dimension
$(2n-1)+\dim\Pol_{2n+1}-2n<\dim\Pol_{2n+1}$, and its projection to $\Pol_{2n+1}$ has measure
zero. For every $f$ outside this projection, $H+f$ satisfies~\ref{H2}, even on $D'$.

\emph{\ref{H1}.} Let $K'=\{p:\ \dist(p,\overline D)\le d_0/2\}\subset D'$. By Sard's theorem
almost every $a\in\R^n$ is a regular value of $\nabla H:D'\to\R^n$; for such $a$ all critical
points of $H_1(p)=H(p)-a\cdot p$ in $D'$ are nondegenerate, and $K'$ contains finitely many of
them, say $p_1,\dots,p_N$. Choose $a$ small. For $t\in\R^n$ close to zero the function
$H_1+t\cdot p$ has exactly one critical point $p_i(t)$ near each $p_i$; it is nondegenerate
and depends analytically on $t$; and, by compactness, these are all its critical points in
$K'$ when $|t|$ is small enough. The critical values
$c_i(t)=H_1(p_i(t))+t\cdot p_i(t)$ satisfy $\nabla_tc_i(t)=p_i(t)$. For $i\ne i'$ the gradient
of $c_i-c_{i'}$ at $t=0$ is $p_i-p_{i'}\ne0$, so near $t=0$ the set $\{c_i=c_{i'}\}$ is
contained in a hypersurface. Taking a small $t$ outside these finitely many hypersurfaces we
obtain a function $H_1+t\cdot p$ satisfying~\ref{H1}.

This completes the proof of Theorem~\ref{thm:class}.\qed

\subsection{Properties of the class}\label{ss:class-properties}
For $H\in\Xz$ let
\[
 \cB=\{p\in D:\ g(p)\ne0,\ p\ \text{is neither a regular point nor a fold point}\}
\]
be the set of \emph{bad points}.

\begin{proposition}\label{prop:class}
Let $H\in\fH$.
\begin{enumerate}[label=\textup{(\alph*)},leftmargin=*]
\item $H$ has finitely many critical points in $\overline D$, and $H$ is Morse with distinct
critical values on $D$ in the sense of Definition~\ref{def:morse}.
\item There are no $p\in\overline D$, $x\in\R^n\setminus\{0\}$ and $t_0>0$ such that the
function $t\mapsto H(p+tx)$ is affine on $[0,t_0]$.
\item The set $\cB$ is the union of finitely many submanifolds $\cB_1,\dots,\cB_{N'}$ of $D$ of
class $C^n$ and of codimension at least two. The union of\/ $\cB$ and the set of critical
points is closed in $D$. The set $\cF$ of fold points is an analytic hypersurface in $D$
or is empty, and its closure in $D$ is contained in the union of\/ $\cF$, $\cB$ and the set of
critical points.
\item Let $p_0\in D$ be a regular point, let $M\in GL(n,\R)$ be a clock chart near $p_0$ with
$A\ne0$ at $p_0$, and let $v,w\in\R^l\setminus\{0\}$. Then $\beta_s(H,p_0;M,v,w)\ne0$ for some
$s$ with $2\le s\le r_0-2$. In particular the mixing function $c_{v,w}$ is not affine on any
interval containing $0$.
\item Let $k\in\R^n\setminus\{0\}$ and $E\in\R$. The function $p\mapsto\cQ_p(k,k)$ does not
vanish identically on any nonempty relatively open subset of the set of regular points of\/
$W_k\cap\Lambda_E$.
\end{enumerate}
\end{proposition}

\begin{proof}
(a) Nondegenerate critical points are isolated and $\overline D$ is compact.

(b) If $H(p+tx)$ were affine in $t\in[0,t_0]$, all its derivatives of order at least two
would vanish at $t=0$, that is, $D^jH(p)[x,\dots,x]=0$ for $j\ge2$, contrary to~\ref{H2}.

(c) By the definition of\/ $\Sigma$ the union of\/ $\cB$ and the set of critical points is
$D\cap(j^3H)^{-1}(\Sigma)$, which is closed in $D$ because $\Sigma$ is closed. Let
$\Sigma'_1,\dots,\Sigma'_{N'}$ be those strata of Lemma~\ref{lem:strata} which are contained
in $\Sigma_0$ and have codimension at most $n$. By~\ref{H3} the map $j^3H$ is transversal to
them on $D$ and does not meet the other strata contained in $\Sigma_0$; hence
$\cB_i=D\cap(j^3H)^{-1}(\Sigma'_i)$ is a submanifold of class $C^n$ whose codimension is that
of\/ $\Sigma'_i$, and $\cB=\bigcup_i\cB_i$. The set $\cF$ is an analytic hypersurface by
Lemma~\ref{lem:fold}(b). A
limit in $D$ of fold points is a point at which $g=0$ or $\cQ$ is degenerate, so it is a
critical point, a fold point or a bad point.

(d) By \eqref{eq:beta-jet} the quadruple $(j^{r_0}_{p_0}H,M,v,w)$ belongs to $\cW_{r_0}$, and
its first component is not in $\Smix$ by~\ref{H4}. Hence the quadruple is not in $\Phi$, which
means that $\beta_s\ne0$ for some $s$ with $2\le s\le r_0-2$. An analytic function with a
nonzero derivative of order $s\ge2$ at $0$ is not affine near $0$.

(e) Suppose that $\cQ(k,k)=0$ on a nonempty relatively open set $O$ of regular points of
$W_k\cap\Lambda_E$. Near $O$ the set $W_k\cap\Lambda_E$ is a submanifold of $D$, defined by
the equations $H=E$ and $k\cdot g=0$; their differentials $g$ and $H''k$ are linearly
independent at the regular points of $W_k$, because $H''k\in\R g$ would mean that $k$ lies in
the kernel of\/ $\cQ$. At the points of $O$ the constant vector field $k$ is
tangent to it, because $dH[k]=k\cdot g=0$ and $d(k\cdot g)[k]=k\cdot H''k=\cQ(k,k)=0$. Hence
for $p\in O$ the segment $p+tk$, $|t|$ small, lies in $O$, and $H(p+tk)=E$, which contradicts
(b).
\end{proof}

The following consequence of (d) is the form in which the mixing condition will be used. Let
$Y\subset\R^l$ be an open set, let $\xi_0,E_0$ be numbers, and let $M\in GL(n,\R)$ be such
that for every $y\in Y$ there is a regular point $p(y)\in D\cap\Lambda_{E_0}$, depending
continuously on $y$, such that $M$ is a clock chart near $p(y)$, the frequencies of $p(y)$
in this chart are $(\xi_0,y)$, and $A\ne0$ at $p(y)$. \textup{(}For instance, $M$ can be a
wall chart and $\xi_0=0$, so that the points $p(y)$ lie on a wall; this is not needed.\textup{)}
Then $\chi$ is an analytic function of $y\in Y$, and we denote by $D\chi(y)$ its derivative.

\begin{corollary}\label{cor:mixing}
In this situation, for all $v,w\in\R^l\setminus\{0\}$ and all $a\in\R$ the set
\[
 \{y\in Y:\ v\cdot D\chi(y)\,w=a\}
\]
is closed in $Y$ and has empty interior. The same is true for the sets
$\{y\in Y:\ v\cdot\chi(y)=a\}$ and
$\{y\in Y:\ v\cdot\chi(y)=v\cdot(y'-y)/\xi'\}$ for every $y'\in\R^l$ and $\xi'\ne0$.
\end{corollary}

\begin{proof}
If the first set contained a ball around $y_1$, then the mixing function $c_{v,w}$ at the point
$p(y_1)$ would satisfy $c_{v,w}'(t)=a$ for small $|t|$, contrary to
Proposition~\ref{prop:class}(d). If $v\cdot\chi$ were constant, or equal to the affine
function $v\cdot(y'-y)/\xi'$, on an open set, then $c_{v,v}$ would be affine near $0$ at the
points of this set.
\end{proof}

\section{The reference energy}\label{sec:energy}

In this section and the next one we fix $H\in\fH$ and an admissible pair
$L=(D_1,D_2)\in\cL(H)$ (Definition~\ref{def:admissible}). The routes of
Section~\ref{sec:routes} are constructed on one level set $\Lambda_{E_*}$ of $H$ and are then
continued to the nearby levels. The \emph{reference energy} $E_*$ is chosen here, before the
perturbation is considered. It must avoid countably many sets of measure zero; the most
important of them concerns the frequencies at the fold points, which have to satisfy
Diophantine conditions on a set of energies of density one at $E_*$.

\subsection{An interval of energies}\label{ss:interval}

\begin{lemma}\label{lem:interval}
There are a regular value $c_0$ of $H|_D$, a number $\delta_0>0$, points $a_1\in D_1$,
$a_2\in D_2$ with $H(a_i)=c_0$, and a connected relatively open subset $N_0$ of\/
$\Lambda_{c_0}$ with compact closure in $\Lambda_{c_0}$, containing $a_1$ and $a_2$, such that
the flow $\phi^t$ of the vector field $g/|g|^2$ has the following properties:
\begin{enumerate}[label=\textup{(\roman*)},leftmargin=*]
\item $\phi^t(p)$ is defined and lies in $D$ for $p\in N_0$ and $|t|<\delta_0$, and
$H(\phi^t(p))=c_0+t$;
\item the map $N_0\times(-\delta_0,\delta_0)\to D$, $(p,t)\mapsto\phi^t(p)$, is an analytic
diffeomorphism onto an open set $N\subset D$ which contains no critical points of $H$;
\item $\phi^t(a_i)\in D_i$ for $|t|<\delta_0$ and $i=1,2$.
\end{enumerate}
\end{lemma}

\begin{proof}
By the definition of an admissible pair there are a regular value $c_0$ of $H|_D$ and a
connected component of\/ $\Lambda_{c_0}$ which contains points $a_1\in D_1$ and $a_2\in D_2$.
This component is a connected analytic hypersurface in $D$, so $a_1$ and $a_2$ are joined in
it by a path, and the path has a connected relatively open neighbourhood $N_0$ with compact
closure in $\Lambda_{c_0}$. The vector field $g/|g|^2$ is analytic near $\overline{N_0}$, and
the derivative of $H$ along it is equal to one, which gives (i) for small $\delta_0$; (iii)
holds after decreasing $\delta_0$. The map in (ii) is a local diffeomorphism because the
field is transversal to $\Lambda_{c_0}$, and it is injective because $t=H(\phi^t(p))-c_0$ and
$p=\phi^{-t}(\phi^t(p))$ are determined by the point $\phi^t(p)$.
\end{proof}

We fix these data and put
\[
 \cI_0=(c_0-\delta_0,c_0+\delta_0),\qquad N_E=N\cap\Lambda_E=\phi^{E-c_0}(N_0),\qquad
 a_i(E)=\phi^{E-c_0}(a_i)\in D_i\cap N_E
\]
for $E\in\cI_0$. Thus $N_E$ is a connected analytic manifold of dimension $m$, relatively
open in $\Lambda_E$, and it joins $D_1$ to $D_2$.

\subsection{Fold branches}\label{ss:branches}
Let $\Pi$ be a rational plane and let
\[
 \cF(\Pi)=\{p\in\cF:\ g(p)\in\Pi,\ \Pi\ \text{is nondegenerate at }p\}.
\]
By Lemma~\ref{lem:edge-fold}(b), near each of its points $\cF(\Pi)$ is an analytic curve on
which $H$ is a coordinate: its point on the level $E$ is the fold point of the edge of\/ $\Pi$.
If $M$ is a clock chart adapted to $\Pi$ on a neighbourhood of an arc $\mathsf a\subset\cF(\Pi)$
on which $H$ is injective, then the fold frequency $\omega_f$ of
Lemma~\ref{lem:edge-fold}(c), that is, the weak frequency $(k_m\cdot g)/(k_n\cdot g)$ at the
point of $\mathsf a$ on the level $E$, is an analytic function on the open interval $H(\mathsf a)$
with $\omega_f'\ne0$, by Lemma~\ref{lem:edge-fold}(d) applied at the points of\/ $\mathsf a$.
Such a triple $\mathfrak b=(\Pi,M,\mathsf a)$ is called a \emph{fold branch}; we write
$\cI_{\mathfrak b}=H(\mathsf a)$ and $\omega_{\mathfrak b}=\omega_f$.

There are countably many rational planes and countably many integer matrices, and a
one-dimensional manifold is covered by countably many arcs. Hence we can fix a countable
family $\mathfrak B$ of fold branches such that for every rational plane $\Pi$, every
$p\in\cF(\Pi)$ and every clock chart $M$ adapted to $\Pi$ near $p$ there is a branch
$(\Pi,M,\mathsf a)\in\mathfrak B$ with $p\in\mathsf a$.

For $x\in\R$ let $\|x\|_\Z$ denote the distance from $x$ to the nearest integer. For an
integer $q\ge1$ let
\[
 \cD_q=\Bigl\{\omega\in\R:\ \|j\omega\|_\Z\ge\frac1{q\,j^2}\ \text{for all integers }j\ge1\Bigr\}.
\]
The sets $\cD_q$ are closed, they increase with $q$, and they contain no rational numbers. The
complement of\/ $\bigcup_q\cD_q$ has measure zero: for fixed $j$ the set of $\omega\in[0,1]$
with $\|j\omega\|_\Z<1/(qj^2)$ has measure at most $2/(qj^2)$, so
$[0,1]\setminus\cD_q$ has measure at most $\pi^2/(3q)$, and the sets $\cD_q$ are invariant
under the translations by integers.

For a fold branch $\mathfrak b$ and $q\ge1$ let
\[
 G_{\mathfrak b,q}=\{E\in\cI_{\mathfrak b}:\ \omega_{\mathfrak b}(E)\in\cD_q\},
\]
and let $G^\circ_{\mathfrak b,q}$ be the set of those points of $G_{\mathfrak b,q}$ which are Lebesgue density
points of $G_{\mathfrak b,q}$.

\subsection{The choice of the reference energy}\label{ss:reference}
Recall the submanifolds $\cB_1,\dots,\cB_{N'}$ of Proposition~\ref{prop:class}(c). For a
primitive vector $k\in\Z^n$ let $\cF^k=\cF\cap W_k$; by Lemma~\ref{lem:fold}(c) the map
$\gamma|_\cF$ is a local diffeomorphism, so $\cF^k$ is an analytic submanifold of\/ $\cF$ of
codimension one, or is empty.

\begin{definition}\label{def:reference}
A number $E_*\in\cI_0$ is a \emph{reference energy} if
\begin{enumerate}[label=\textup{(E\arabic*)},leftmargin=*]
\item\label{E1} $E_*$ is a regular value of $H|_D$;
\item\label{E2} $E_*$ is a regular value of $H|_{\cB_i}$ for $i=1,\dots,N'$;
\item\label{E3} $E_*$ is a regular value of $H|_{\cF^k}$ for every primitive $k\in\Z^n$;
\item\label{E4} for every fold branch $\mathfrak b\in\mathfrak B$ with $E_*\in\cI_{\mathfrak b}$ there is $q$ with
$E_*\in G^\circ_{\mathfrak b,q}$.
\end{enumerate}
\end{definition}

\begin{proposition}\label{prop:reference}
The set of reference energies has full Lebesgue measure in $\cI_0$. If $E_*$ is a reference
energy, then:
\begin{enumerate}[label=\textup{(\alph*)},leftmargin=*]
\item $\Lambda_{E_*}$ is an analytic hypersurface in $D$. The set $\cB\cap\Lambda_{E_*}$ is
closed in $\Lambda_{E_*}$ and is contained in the union of finitely many $C^n$ submanifolds
of\/ $\Lambda_{E_*}$ of dimension at most $m-2$.
\item $\cF_{E_*}$ is an analytic hypersurface in $\Lambda_{E_*}$, or is empty; its closure in
$\Lambda_{E_*}$ is contained in $\cF_{E_*}\cup\cB$. For every primitive $k\in\Z^n$ the set
$\cF_{E_*}\cap W_k$ is an analytic submanifold of\/ $\Lambda_{E_*}$ of dimension $m-2$, or is
empty.
\item Let $\Pi$ be a rational plane, let $p\in\cF_{E_*}$ be a fold point at which $\Pi$ is
nondegenerate, and let $M$ be a clock chart adapted to $\Pi$ near $p$. Let $\omega_f$ be the
corresponding fold frequency, defined near $E_*$. Then there is $q_0$ such that for every
$q\ge q_0$ the number $\omega_f(E_*)$ belongs to $\cD_q$ and $E_*$ is a density point of the
set $\{E:\ \omega_f(E)\in\cD_q\}$. In particular $\omega_f(E_*)$ is irrational, and
\[
 \{k\in\Z^n:\ k\cdot g(p)=0\}=\Gamma_\Pi .
\]
\item For finitely many triples $(\Pi_i,p_i,M_i)$ as in \textup{(c)}, with fold frequencies
$\omega_{f,i}$, there is $q$ such that
\[
 \lim_{\delta\to0}\frac1{2\delta}\,
 \bigl|\{E\in(E_*-\delta,E_*+\delta):\ \omega_{f,i}(E)\in\cD_q\ \text{for all }i\}\bigr|=1 .
\]
\end{enumerate}
\end{proposition}

\begin{proof}
\emph{Full measure.} The function $H$ has finitely many critical points in $D$, so \ref{E1}
excludes finitely many values. The manifolds $\cB_i$ are of class $C^n$ and of dimension at
most $n-2$, and the manifolds $\cF^k$ are analytic; by Theorem~\ref{thm:sard-general} each of
the conditions \ref{E2}, \ref{E3} excludes a set of measure zero, and there are countably many
of them. Let $\mathfrak b\in\mathfrak B$. The sets $G_{\mathfrak b,q}$ increase with $q$, and
\[
 \cI_{\mathfrak b}\setminus\bigcup_qG_{\mathfrak b,q}=\omega_{\mathfrak b}^{-1}\Bigl(\R\setminus\bigcup_q\cD_q\Bigr)
\]
has measure zero, because $\omega_{\mathfrak b}$ is a local diffeomorphism. By the Lebesgue density
theorem each set $G_{\mathfrak b,q}\setminus G^\circ_{\mathfrak b,q}$ has measure zero. Hence the set of
$E\in\cI_{\mathfrak b}$ which belong to no $G^\circ_{\mathfrak b,q}$ has measure zero, and $\mathfrak B$ is
countable.

(a) follows from \ref{E1}, \ref{E2} and Proposition~\ref{prop:class}(c): if $E_*$ is a regular
value of $H|_{\cB_i}$, then $\cB_i\cap\Lambda_{E_*}$ is a submanifold of dimension
$\dim\cB_i-1\le n-3$.

(b) The first assertion follows from Lemma~\ref{lem:fold}(b) and
Proposition~\ref{prop:class}(c), and the second one from \ref{E3}, since
$\dim\cF^k-1=n-3$.

(c) We have $p\in\cF(\Pi)$, so there is a branch $\mathfrak b=(\Pi,M,\mathsf a)\in\mathfrak B$ with
$p\in\mathsf a$, and $\omega_f=\omega_{\mathfrak b}$ near $E_*$. By \ref{E4}, $E_*\in G^\circ_{\mathfrak b,q_0}$ for
some $q_0$. For $q\ge q_0$ we have $G_{\mathfrak b,q}\supset G_{\mathfrak b,q_0}$, so $E_*\in G_{\mathfrak b,q}$ and $E_*$ is
a density point of $G_{\mathfrak b,q}$. The set $\cD_q$ contains no rational numbers. Finally, let
$k\in\Z^n$ be resonant at $p$. In the chart $M$ we have $k=\sum_{i\le l}a_ik_i+a_mk_m+a_nk_n$
with integer coefficients, and $k\cdot g(p)=\nu\,(a_m\omega_f(E_*)+a_n)$, because the
frequencies of the strong angles vanish at $p$. Since $\omega_f(E_*)$ is irrational,
$a_m=a_n=0$ and $k\in\Gamma_\Pi$.

(d) Take for $q$ the largest of the numbers $q_0$ of (c); a finite intersection of sets of
density one at $E_*$ has density one at $E_*$.
\end{proof}

From now on $E_*$ denotes a fixed reference energy. By (a) and (b) the complement of the set of
regular points in $\Lambda_{E_*}$ is the closed set $\cF_{E_*}\cup(\cB\cap\Lambda_{E_*})$,
which is nowhere dense; outside a set of codimension two it is the smooth fold hypersurface
$\cF_{E_*}$.

\section{Two routes}\label{sec:routes}

We keep the function $H\in\fH$, the admissible pair $L=(D_1,D_2)$, the data of
Lemma~\ref{lem:interval} and a reference energy $E_*$. In this section we construct, on the
level $E_*$, two \emph{routes} from $D_1$ to $D_2$: chains of arcs along which the frequency
direction moves on rational lines. Along such an arc the unperturbed tori carry $n-2$
independent resonances, and consecutive arcs meet at points where the tori are periodic. The
perturbed orbits of Theorems~\ref{thm:A}--\ref{thm:C} will follow one of the two routes. The
construction also takes into account a finite set of resonances which is given in advance:
the harmonics of the trigonometric polynomial by which the perturbation is approximated.

\subsection{Notation}\label{ss:routes-notation}
Throughout the section
\[
 \cC=N_{E_*}
\]
is the connected analytic manifold of dimension $m=n-1\ge2$ of Section~\ref{ss:interval}; it
is relatively open in $\Lambda_{E_*}$ and contains the points $a_i=a_i(E_*)\in D_i$. We write
$\cC^{\mathrm{reg}}$ for the set of regular points of\/ $\cC$ and $\cF_*=\cF\cap\cC$. By
Proposition~\ref{prop:reference} the set $\cC^{\mathrm{reg}}$ is open and dense in $\cC$, the
map $\gamma:\cC^{\mathrm{reg}}\to\PP^{n-1}$ is a local diffeomorphism, and
$\cC\setminus\cC^{\mathrm{reg}}=\cF_*\cup(\cB\cap\cC)$.

We fix a finite set $\cK\subset\Z^n$ of primitive vectors, no two of which are proportional.
Its elements are called the \emph{old rows}, and the walls $W_k$, $k\in\cK$, the \emph{old
walls}. A point $x\in\cC$ is \emph{rational} if $\gamma(x)$ is a rational point of
$\PP^{n-1}$; then
\[
 \Gamma_x=\{\kappa\in\Z^n:\ \kappa\cdot g(x)=0\}
\]
is a saturated lattice of rank $m$ and $\Gamma_x\otimes\R=T_x$.

A \emph{frequency box} is a pair $(\cN,M)$, where $\cN\subset\cC^{\mathrm{reg}}$ is open and
$M$ is an integer clock chart on a neighbourhood of\/ $\cN$ whose frequency map $\omega$ maps
$\cN$ diffeomorphically onto a convex open subset of\/ $\R^m$. For $x,x'\in\cN$ the arc
\[
 [x,x']_\cN=\omega^{-1}\bigl([\omega(x),\omega(x')]\bigr)\subset\cN
\]
is called a \emph{straight segment}; its \emph{direction} is $\omega(x')-\omega(x)$. A change
of integer clock charts is a projective transformation of the coordinates $\omega$ with
rational coefficients. Hence $\gamma$ maps a straight segment onto a segment of a projective
line of\/ $\PP^{n-1}$, and this line is rational if $\omega(x)$ and $\omega(x')$ are rational
points.

\subsection{Routes}\label{ss:routes-def}

\begin{definition}\label{def:segment}
An \emph{edge segment} is a pair $(\Pi,\seg)$, where $\Pi$ is a rational plane and
$\seg\subset\cC$ is a compact arc contained in the edge set of\/ $\Pi$, such that $\Pi$ is
nondegenerate at every point of $\seg$ and $\seg\cap\cB=\varnothing$. The segment is
\emph{ordinary} if all points of $\seg$ are regular.
\end{definition}

By Lemma~\ref{lem:edge} the arc $\seg$ is analytic, and its points are regular points or fold
points. If $(\cN,M)$ is a frequency box and $x,x'\in\cN$ have rational frequencies, then by
Lemma~\ref{lem:nonisotropic} the straight segment $[x,x']_\cN$ is an ordinary edge segment if
and only if its direction is non-isotropic at each of its points.

At the nodes of a route the Hessian must satisfy a condition which we now state. Let $x$ be a
rational regular point, let $\Gamma_0\subset\Gamma_x$ be a saturated sublattice of rank $m-2$
such that the restriction of\/ $\cQ_x$ to $\Gamma_0\otimes\R$ is nondegenerate, and let
$\kappa_1,\kappa_2\in\Gamma_x$ be such that $\Gamma_0$, $\kappa_1$ and $\kappa_2$ span a
lattice of rank $m$. For $n=3$ we have $\Gamma_0=0$. Let $\kappa_i^\perp$ be the component of
$\kappa_i$ in the $\cQ_x$-orthogonal complement of\/ $\Gamma_0\otimes\R$ in $T_x$, and put
\[
 A=\cQ_x(\kappa_1^\perp,\kappa_1^\perp),\qquad
 C=\cQ_x(\kappa_2^\perp,\kappa_2^\perp),\qquad
 b=\frac{\cQ_x(\kappa_1^\perp,\kappa_2^\perp)}{A}\quad(A\ne0).
\]

\begin{definition}\label{def:node-condition}
The ordered pair $(\kappa_1,\kappa_2)$ satisfies the \emph{node condition} at $x$ relative to
$\Gamma_0$ if
\begin{equation}\label{eq:node}
 A\neq0,\qquad 0<|b|<\tfrac18,\qquad C\,(C-Ab^2)>0 .
\end{equation}
The row $\kappa_1$ is then called \emph{senior} and $\kappa_2$ \emph{junior}.
\end{definition}

On the plane spanned by $\kappa_1^\perp,\kappa_2^\perp$ we have
\[
 \cQ_x\bigl(s_1\kappa_1^\perp+s_2\kappa_2^\perp\bigr)=A\,(s_1+b\,s_2)^2+(C-Ab^2)\,s_2^2 ,
\]
so \eqref{eq:node} says that the two rows are coupled by a small nonzero coefficient $b$ and
that the square $C$ of the junior row has the same sign as the coefficient $C-Ab^2$ which
remains after the senior row is eliminated. The condition does not change if $\kappa_i$ is
replaced by $\pm\kappa_i$ plus an element of\/ $\Gamma_0$, or if $\cQ_x$ is multiplied by a
nonzero number; in particular it can be checked with the form $h_{zz}$ of any clock chart.

\begin{definition}\label{def:route}
Let $U\subset D$ be open. A \emph{route in $U$} is a finite sequence of edge segments
$(\Pi_i,\seg_i)$, $1\le i\le r$, with the following properties.
\begin{enumerate}[label=\textup{(R\arabic*)},leftmargin=*]
\item\label{R1} $\seg_i\subset U\cap\cC$, and $\seg_i$ has end points $x_{i-1}$ and $x_i$,
where $x_0\in D_1$ and $x_r\in D_2$. Moreover $\seg_i\cap\seg_{i+1}=\{x_i\}$ and
$\seg_i\cap\seg_j=\varnothing$ if\/ $|i-j|\ge2$.
\item\label{R2} $\Pi_i\ne\Pi_{i+1}$, and for $0<i<r$ the point $x_i$ is a regular point which
lies on no old wall. These points are called the \emph{free turns}.
\item\label{R3} Every $\seg_i$ contains finitely many fold points, and they lie in its
interior.
\item\label{R4} Every $\seg_i$ meets the old walls in finitely many points, which lie in its
interior. Each of them is a regular point $x$ lying on exactly one old wall $W_k$, with
$\cQ_x(k,k)\ne0$ and $k\notin\Gamma_{\Pi_i}$. These points are called the \emph{old-wall
nodes}.
\end{enumerate}
The \emph{nodes} of the route are its free turns and its old-wall nodes. The union of the arcs
$\seg_i$ is denoted by $|\mathfrak r|$ if the route is denoted by $\mathfrak r$.
\end{definition}

By \ref{R1} the set $|\mathfrak r|$ is a simple arc from $D_1$ to $D_2$. The nodes are
rational points. At a free turn $x_i$ the vector $g(x_i)$ spans the line
$\Pi_i\cap\Pi_{i+1}$, and
\[
 \Gamma_{x_i}\supset\Gamma_{\Pi_i}+\Gamma_{\Pi_{i+1}},\qquad
 \Gamma_0:=\Gamma_{\Pi_i}\cap\Gamma_{\Pi_{i+1}},\qquad
 \Gamma_{\Pi_i}=\Gamma_0\oplus\Z\kappa,\quad\Gamma_{\Pi_{i+1}}=\Gamma_0\oplus\Z\kappa' ,
\]
where $\Gamma_0$ is a saturated lattice of rank $n-3$, the set of integer vectors orthogonal
to the three-dimensional space $\Pi_i+\Pi_{i+1}$, and the \emph{active rows} $\kappa,\kappa'$
are determined up to sign and up to addition of elements of\/ $\Gamma_0$. At an old-wall node
$x\in\seg_i\cap W_k$ the resonance module $\Gamma_x$ contains $\Z k\oplus\Gamma_{\Pi_i}$, a
lattice of rank $m$.

\begin{definition}\label{def:turn-condition}
A free turn $x_i$ of a route \emph{satisfies the node condition} if\/ $\cQ_{x_i}$ is
nondegenerate on $\Gamma_0\otimes\R$ and one of the pairs $(\kappa,\kappa')$,
$(\kappa',\kappa)$ of its active rows satisfies \eqref{eq:node} relative to $\Gamma_0$.
\end{definition}

\subsection{The main result}\label{ss:routes-main}
The behaviour of a route at an old wall is described in a wall chart. A \emph{pad} for an old
row $k\in\cK$ is a triple $(\cN,M,Y)$, where $M$ is an integer wall chart for $k$,
$Y\subset\R^l$ is an open ball, and $\cN\subset\cC^{\mathrm{reg}}$ is an open set such that
$(\cN,M)$ is a frequency box, $\omega(\cN)=(-\xi_1,\xi_1)\times Y$ for some $\xi_1>0$, the
function $A=h_{zz}[e_1,e_1]$ does not vanish on $\cN$, and $\cN$ meets no old wall other than
$W_k$. Thus $W_k\cap\cN=\{\xi=0\}$ is parametrized by $y\in Y$, and the mixing vector $\chi$
and the matrix $S$ of \eqref{eq:wall-block} are analytic functions on $\cN$; we write
$A(y),\chi(y),S(y)$ for their values at the point of the wall with frequencies $(0,y)$. The
signature of the nondegenerate matrix $\sign(A)\,S(y)$ does not depend on $y\in Y$.

Let $k_1=k,k_2,\dots,k_n$ be the rows of $M$. An \emph{integer datum} is a triple $(V,a,j)$,
where $V$ is an integer $l\times l$ matrix with $\det V\ne0$ and $a,j\in\Z^l$. Its \emph{rows}
are the vectors
\begin{equation}\label{eq:new-rows}
 r_i=a_i\,k_1+\sum_{s=1}^lV_{is}\,k_{s+1}-j_i\,k_n\in\Z^n\qquad(1\le i\le l),
\end{equation}
its \emph{plane} is $\Pi=\{p\in\R^n:\ r_i\cdot p=0\ \text{for }1\le i\le l\}$, and its
\emph{node} is the point of\/ $W_k\cap\cN$ with $y=V^{-1}j$, provided that $V^{-1}j\in Y$.

\begin{definition}\label{def:tolerance}
Let $(\cN,M,Y)$ be a pad, let $\varepsilon>0$, let $Y'\subset Y$ and $\cO\subset\R^l$ be
nonempty open sets, and let $\mathsf G$ be a nondegenerate symmetric $l\times l$ matrix which
has the signature of\/ $\sign(A)S$. An integer datum $(V,a,j)$ is
\emph{$(\varepsilon,Y',\cO,\mathsf G)$-admissible} if
\begin{enumerate}[label=\textup{(W\arabic*)},leftmargin=*]
\item\label{W1} the rows of the $l\times(l+1)$ matrix $(V,-j)$ span a saturated sublattice of\/
$\Z^{l+1}$;
\item\label{W2} $y_V:=V^{-1}j\in Y'$;
\item\label{W3} $b:=a+V\chi(y_V)\in\cO$;
\item\label{W4} there is $d>0$ such that
$\bigl\|\sign(A)\,V\,S(y_V)\,V^t/d-\mathsf G\bigr\|<\varepsilon$ and $|A(y_V)|/d<\varepsilon$.
\end{enumerate}
\end{definition}

The meaning of these conditions is explained by Lemma~\ref{lem:datum} below: the rows $r_i$
form a basis of the resonance module of an edge which crosses the old wall at the node, the
vector $b$ consists of the coupling coefficients of these rows with the old row $k$, and
\ref{W4} says that after the old row is eliminated the Hessian on the new rows is, up to a
large positive factor and the sign of $A$, close to the prescribed matrix $\mathsf G$. For
instance, $\mathsf G$ can be a diagonal matrix of signs, or of signs multiplied by prescribed
positive weights.

\begin{theorem}[two routes]\label{thm:routes}
Let $H\in\fH$, let $L=(D_1,D_2)\in\cL(H)$, let $E_*$ be a reference energy, and let $\cK$ be a
finite set of old rows. There exist
\begin{itemize}[leftmargin=*]
\item open sets $U^1,U^2\subset D$ whose closures are compact, contained in $D$ and disjoint,
and
\item for $\varrho=1,2$ finitely many pads $(\cN^\varrho_i,M^\varrho_i,Y^\varrho_i)$,
$1\le i\le n_\varrho$, for old rows $k^\varrho_i\in\cK$, with
$\cN^\varrho_i\subset U^\varrho$ and with pairwise disjoint closures,
\end{itemize}
such that the following holds. For every $\varepsilon>0$ and every choice of nonempty open
sets $Y'^\varrho_i\subset Y^\varrho_i$ and $\cO^\varrho_i\subset\R^l$ and of matrices
$\mathsf G^\varrho_i$ as in Definition~\ref{def:tolerance} there are a route
$\mathfrak r^1$ in $U^1$ and a route $\mathfrak r^2$ in $U^2$ with the following properties.
\begin{enumerate}[label=\textup{(\alph*)},leftmargin=*]
\item \emph{Old walls.} Every old-wall node of\/ $\mathfrak r^\varrho$ lies in one of the pads
$\cN^\varrho_i$, and each pad contains at most one of them. If the node $x$ lies in
$\cN^\varrho_i$ and on the edge segment $(\Pi,\seg)$, then $\Pi$ and $x$ are the plane and
the node of an
$(\varepsilon,Y'^\varrho_i,\cO^\varrho_i,\mathsf G^\varrho_i)$-admissible integer datum.
For $n\ge4$ each pad contains exactly one old-wall node.
\item \emph{Free turns.} Every free turn of\/ $\mathfrak r^1$ and of\/ $\mathfrak r^2$
satisfies the node condition \textup{(}Definition~\ref{def:turn-condition}\textup{)}.
\item \emph{Folds.} At every fold point $p$ of an edge segment $(\Pi,\seg)$ of the routes
the conclusions of Proposition~\ref{prop:reference}\textup{(c)} hold; in particular
$\Gamma_p=\Gamma_\Pi$.
\item \emph{The case $n=3$.} For $n=3$ the matrices $\mathsf G^\varrho_i$ are nonzero
numbers. Assume that $\varepsilon<\frac12|\mathsf G^\varrho_i|$ for all of them and that all
the windows $\cO^\varrho_i$ are contained in $(-\frac18,\frac18)\setminus\{0\}$. Let
$\cK_{\mathrm{new}}$ be the set of the primitive generators
$\kappa$ of the modules $\Gamma_\Pi=\Z\kappa$ of all edge segments of both routes, where
$\kappa$ and $-\kappa$ are identified; it is disjoint from $\cK$. There is a total order on
$\cK\cup\cK_{\mathrm{new}}$, called \emph{seniority}, in which every old row is senior to
every element of\/ $\cK_{\mathrm{new}}$, such that
\begin{itemize}[leftmargin=*]
\item at every free turn of either route the pair \textup{(}senior active row, junior active
row\textup{)} satisfies \eqref{eq:node};
\item at every old-wall node $x\in W_k$ on an edge segment with $\Gamma_\Pi=\Z\kappa$ the pair
$(k,\kappa)$ satisfies \eqref{eq:node}.
\end{itemize}
Moreover, for every edge segment $(\Pi,\seg)$ of the routes there is an edge segment
$(\Pi,\hat\seg)$ with $\hat\seg\supset\seg$, which continues $\seg$ beyond each of its end
points that is a free turn, with the following properties. For
$\kappa\in\cK_{\mathrm{new}}$ let $C_\kappa$ be the union of the arcs $\hat\seg$ of the edge
segments of both routes with $\Gamma_\Pi=\Z\kappa$, and let
\[
 F_\kappa=\bigl\{x\in\textstyle\bigcup\hat\seg:\ \kappa\cdot g(x)=0\bigr\}\setminus C_\kappa ,
\]
where the union is taken over all edge segments of both routes.
\begin{enumerate}[label=\textup{(\roman*)},leftmargin=*]
\item The points of $\hat\seg\setminus\seg$ are regular and lie on no old wall. If\/
$(\Pi,\seg)$ and $(\Pi',\seg')$ are two different edge segments of the routes, then
$\hat\seg\cap\hat\seg'=\seg\cap\seg'$; thus two of the arcs $\hat\seg$ meet only at a free
turn which is a common end point of their segments.
\item An old row $k$ is resonant at a point of the arcs $\hat\seg$ only if this point is an
old-wall node on $W_k$. At an old-wall node $x\in W_k$ on an edge segment with
$\Gamma_\Pi=\Z\kappa$ the only elements of\/ $\cK\cup\cK_{\mathrm{new}}$ which are resonant
are $k$ and $\kappa$; at a free turn the only such elements are its two active rows.
\item The set $F_\kappa$ is finite, its points are regular, and none of them is a node or a
fold point of the routes. A point $x\in F_\kappa$ lies on exactly one of the arcs $\hat\seg$,
and if\/ $\Gamma_\Pi=\Z\kappa'$ for this arc, then $\kappa$ and $\kappa'$ are the only
elements of\/ $\cK\cup\cK_{\mathrm{new}}$ which are resonant at $x$.
\end{enumerate}
\end{enumerate}
\end{theorem}

The proof occupies Sections~\ref{ss:routes-arcs}--\ref{ss:routes-three}. The order of the
quantifiers is essential. The sets $U^\varrho$ and the pads depend only on $H$, $L$, $E_*$ and
$\cK$. The accuracy $\varepsilon$, the smaller sets $Y'$ and the windows $\cO$ for the
coupling coefficients are chosen afterwards and are arbitrary; in the subsequent parts they are
dictated by the model systems. The integer rows of the routes are chosen last, and they are
not bounded in terms of the preceding data. In particular, we do not claim that the coupling
coefficients $b$ can be placed in a window which shrinks as the length of the rows grows.

\begin{remark}\label{rem:extensions}
Since the plane $\Pi_i$ is nondegenerate at the end points of $\seg_i$, the edge set of\/
$\Pi_i$ continues beyond them as an analytic curve (Lemma~\ref{lem:edge}). Thus arcs
$\hat\seg_i\supset\seg_i$ which continue $\seg_i$ beyond its end points that are free turns
exist for every $n$, and by compactness they can be chosen so short that
$\hat\seg_i\cap\hat\seg_j=\seg_i\cap\seg_j$ for any two different segments of the two routes
and that the points of $\hat\seg_i\setminus\seg_i$ are regular and lie on no old wall; the
latter is possible because a free turn is a regular point on no old wall. For $n\ge4$ a row
can be resonant along a whole arc of another edge, and no analogue of the finite sets
$F_\kappa$ is used.
\end{remark}

\subsection{Algebra of the nodes}\label{ss:nodes}

\begin{lemma}[free turns]\label{lem:turn}
Let $x$ be a rational regular point, let $\Pi\ne\Pi'$ be rational planes containing $g(x)$, and
let $u,u'$ be the directions of the lines $\PP(\Pi),\PP(\Pi')$ in a clock chart at $x$. Let
$\Gamma_0=\Gamma_\Pi\cap\Gamma_{\Pi'}$ and let $\kappa,\kappa'$ be the active rows.
\begin{enumerate}[label=\textup{(\alph*)},leftmargin=*]
\item $\Gamma_0\otimes\R=\tau\{a\in\R^m:\ a\cdot u=a\cdot u'=0\}$, and $\cQ_x$ is nondegenerate
on $\Gamma_0\otimes\R$ if and only if\/
$\Delta:=B(u,u)\,B(u',u')-B(u,u')^2\ne0$.
\item If\/ $\Delta\ne0$, there are nonzero numbers $t,t'$ such that
\begin{gather*}
 \cQ_x(\kappa^\perp,\kappa^\perp)=\frac{\nu\,t^2B(u,u)}{\Delta},\qquad
 \cQ_x(\kappa'^\perp,\kappa'^\perp)=\frac{\nu\,t'^2B(u',u')}{\Delta},\\
 \cQ_x(\kappa^\perp,\kappa'^\perp)=-\frac{\nu\,tt'B(u,u')}{\Delta}.
\end{gather*}
\item If $u$ and $u'$ are non-isotropic and $0<R(u,u')<\frac18$, then the free turn satisfies
the node condition: \eqref{eq:node} holds for the active rows taken in the order in which
$|A|\ge|C|$.
\item Let $n=3$, so that $\Gamma_0=0$ and $\Delta\ne0$, and let $u,u'$ be non-isotropic. Then
$\cQ_x(\kappa,\kappa)$ and $\cQ_x(\kappa',\kappa')$ are different from zero,
$\cQ_x(\kappa,\kappa')\ne0$ if and only if $B(u,u')\ne0$, and
\[
 \sign\bigl(\cQ_x(\kappa,\kappa)\,\cQ_x(\kappa',\kappa')\bigr)=\sign\bigl(B(u,u)\,B(u',u')\bigr).
\]
If\/ $0<|b|<\frac18$ for the pair $(\kappa,\kappa')$, then \eqref{eq:node} holds for this pair
if and only if either $h_{zz}$ is definite at $x$ or\/
$\cQ_x(\kappa,\kappa)$ and $\cQ_x(\kappa',\kappa')$ have opposite signs.
\item Let $n=3$. The assertions of \textup{(d)} remain true if $x$ is an arbitrary regular
point, $\Pi\ne\Pi'$ are arbitrary two-dimensional subspaces of\/ $\R^3$ containing $g(x)$,
with the directions $u,u'$ of\/ $\PP(\Pi),\PP(\Pi')$ as above, and $\kappa,\kappa'$ are
nonzero vectors of the lines $\Pi^\perp$ and $\Pi'^\perp$ of\/ $T_x$; here
$A=\cQ_x(\kappa,\kappa)$, $b=\cQ_x(\kappa,\kappa')/A$ and $C=\cQ_x(\kappa',\kappa')$ in
\eqref{eq:node}.
\end{enumerate}
\end{lemma}

\begin{proof}
(a) By \eqref{eq:annihilator}, $\Gamma_\Pi\otimes\R=\Pi^\perp=\tau\{a\cdot u=0\}$ and similarly
for $\Pi'$; the intersection of these spaces is $(\Pi+\Pi')^\perp=\Gamma_0\otimes\R$. The second
assertion follows from Lemma~\ref{lem:level}(c) and Lemma~\ref{lem:duality}, applied to
$q=h_{zz}$ and $\mathsf W=\{a\cdot u=a\cdot u'=0\}$, whose annihilator is spanned by $u$ and
$u'$.

(b) By Lemma~\ref{lem:duality} the form induced by $h_{zz}$ on $\R^m/\mathsf W$ is dual to the
restriction of $B$ to the plane spanned by $u,u'$. Let $\epsilon,\epsilon'$ be the basis of\/
$\R^m/\mathsf W$ dual to $u,u'$. In this basis the induced form has the matrix
\[
 \begin{pmatrix}B(u,u)&B(u,u')\\ B(u,u')&B(u',u')\end{pmatrix}^{-1}
 =\frac1\Delta\begin{pmatrix}B(u',u')&-B(u,u')\\ -B(u,u')&B(u,u)\end{pmatrix}.
\]
The class of $\tau^{-1}\kappa$ in $\R^m/\mathsf W$ is nonzero and vanishes on $u$, so it is
$t\epsilon'$ with $t\ne0$; similarly the class of $\tau^{-1}\kappa'$ is $t'\epsilon$. Since
$\cQ_x(\tau a,\tau a')=\nu h_{zz}[a,a']$, this gives the three formulas.

(c) By (b), $\Delta\ne0$ because $R<1$, and with $A=\cQ_x(\kappa^\perp,\kappa^\perp)$,
$C=\cQ_x(\kappa'^\perp,\kappa'^\perp)$ we have $A\ne0\ne C$ and
$\cQ_x(\kappa^\perp,\kappa'^\perp)^2=R^2|A|\,|C|$. Let $|A|\ge|C|$. Then
$|b|=R\sqrt{|C|/|A|}\in(0,\frac18)$ and $Ab^2=R^2\,\sign(A)\,|C|$, so
\[
 C\,(C-Ab^2)=C^2\bigl(1-R^2\sign(AC)\bigr)>0 .
\]

(d) For $m=2$ the number $\Delta$ is the determinant of the nondegenerate form $B$ in the
basis $u,u'$. The first assertions follow from (b), where now $\kappa^\perp=\kappa$. Further,
$C(C-Ab^2)=(C/A)\bigl(AC-(Ab)^2\bigr)$, and $AC-(Ab)^2$ is the determinant of\/ $\cQ_x$ in the
basis $\kappa,\kappa'$ of $T_x$. It is positive if $h_{zz}$ is definite, and then $C/A>0$; it
is negative if $h_{zz}$ is indefinite, and then the product is positive exactly when $C/A<0$.

(e) The computation \eqref{eq:annihilator} does not use rationality, so
$\Pi^\perp=\tau\{a\cdot u=0\}$ and $\Pi'^\perp=\tau\{a\cdot u'=0\}$; these are the lines of\/
$T_x$ spanned by $\kappa$ and $\kappa'$. Hence $\tau^{-1}\kappa$ is a nonzero vector which
vanishes on $u$, and similarly for $\kappa'$. For $m=2$ we have $\mathsf W=0$, and the proofs
of (b) and (d) use only these facts, with $\kappa^\perp=\kappa$ and $\kappa'^\perp=\kappa'$.
\end{proof}

\begin{lemma}[integer data]\label{lem:datum}
Let $(\cN,M,Y)$ be a pad for $k$ and let $(V,a,j)$ be an integer datum satisfying \ref{W1},
with $y_V=V^{-1}j\in Y$. Let $x$ be its node, $\Pi$ its plane and $r_1,\dots,r_l$ its rows.
\begin{enumerate}[label=\textup{(\alph*)},leftmargin=*]
\item $r_1,\dots,r_l$ is a basis of\/ $\Gamma_\Pi$, and $\Gamma_x=\Z k\oplus\Gamma_\Pi$.
\item The edge set of\/ $\Pi$ in $\cN$ is the curve $\{y=V^{-1}(j-a\,\xi)\}$; it passes through
$x$ and is transversal to the wall.
\item At every point of this curve $r_i=\tau(a_i,V_{i1},\dots,V_{il})$, and in the basis
$r_1,\dots,r_l$ the form $\nu^{-1}\cQ$ on $\Pi^\perp$ has the matrix
\[
 V\,S\,V^t+A\,\tilde b\,\tilde b^{\,t},\qquad \tilde b=a+V\chi ,
\]
where $A$, $\chi$ and $S$ are evaluated at the point. At the node, in the basis
$k,r_1,\dots,r_l$ of\/ $T_x$,
\begin{equation}\label{eq:wall-node-form}
 \nu^{-1}\cQ_x=\begin{pmatrix}A&A\,b^t\\ A\,b&V\,S\,V^t+A\,b\,b^t\end{pmatrix},
 \qquad b=a+V\chi(y_V).
\end{equation}
\item Let $q$ be the smallest positive integer such that $q\,y_V\in\Z^l$. Then $q=|\det V|$.
\end{enumerate}
\end{lemma}

\begin{proof}
We write the vectors of\/ $\Z^n$ in the basis $k_1,\dots,k_n$ as rows
$(c_1,c',c_n)\in\Z\times\Z^l\times\Z$. Such a vector is resonant at the point with
frequencies $(\xi,y)$ if and only if $c_1\xi+c'\cdot y+c_n=0$.

(b) The rows $r_i=(a_i,V_i,-j_i)$ are resonant if and only if $a\xi+Vy-j=0$.

(a) At the node, $\Gamma_x=\Z k\oplus\Gamma'$, where $\Gamma'$ is the lattice of the integer
vectors $(0,c',c_n)$ with $c'\cdot y_V+c_n=0$. The rows of $(V,-j)$ belong to the lattice
$\{(c',c_n)\}$ of rank $l$ and span a saturated sublattice of the same rank, hence the whole
lattice. Since $r_i=(0,V_i,-j_i)+a_ik$, we obtain $\Gamma_x=\Z k\oplus\Z r_1\oplus\dots\oplus\Z r_l$.
A direct summand of a saturated lattice is saturated, so the $r_i$ span a saturated lattice of
rank $l$ contained in $\Gamma_\Pi$, that is, $\Gamma_\Pi$ itself.

(c) By \eqref{eq:tau}, $\tau(a_i,V_i)=a_ik_1+\sum_sV_{is}k_{s+1}-(a_i\xi+V_i\cdot y)k_n=r_i$
on the curve. The matrices are obtained by substituting the vectors $(a_i,V_i)$ and $e_1$
into \eqref{eq:wall-block}.

(d) The projection $(c',c_n)\mapsto c'$ maps the lattice spanned by the rows of $(V,-j)$,
which by (a) is $\{(c',c_n):\ c'\cdot y_V+c_n=0\}$, isomorphically onto
$\{c'\in\Z^l:\ c'\cdot y_V\in\Z\}$. Hence the latter lattice is spanned by the rows of $V$ and
has index $|\det V|$ in $\Z^l$. On the other hand, it is the kernel of the homomorphism
$\Z^l\to\R/\Z$, $c'\mapsto c'\cdot y_V$, whose image is the cyclic group of order $q$.
\end{proof}

\begin{lemma}[clocks and indices at a node]\label{lem:node-clock}
\begin{enumerate}[label=\textup{(\alph*)},leftmargin=*]
\item Let $x$ be a rational point, let $M$ be an integer clock chart near $x$ and let $q$ be
the least common denominator of the frequencies $\omega(x)\in\Q^m$. If $\widehat M$ is an
integer clock chart near $x$ whose first $m$ rows form a basis of\/ $\Gamma_x$, then
$\widehat\omega(x)=0$ and $\widehat\nu(x)=\nu(x)/q$.
\item At a free turn, in the notation of Section~\textup{\ref{ss:routes-def}}, the lattice
$\Gamma_x/\Gamma_0$ is isomorphic to $\Z^2$, the classes of the active rows $\kappa,\kappa'$
are primitive in it, and there are $\lambda\in\Gamma_x$ and an integer $c$ such that
\[
 \Gamma_x=\Gamma_0\oplus\Z\kappa\oplus\Z\lambda,\qquad
 \kappa'\equiv c\,\kappa\pm N_x\lambda\pmod{\Gamma_0},\qquad
 N_x=\bigl[\Gamma_x:\Gamma_{\Pi}+\Gamma_{\Pi'}\bigr].
\]
The group $\Gamma_x/(\Gamma_\Pi+\Gamma_{\Pi'})$ is cyclic of order $N_x$.
\end{enumerate}
\end{lemma}

\begin{proof}
(a) The homomorphism $\Z^n\to\R$, $\kappa\mapsto\kappa\cdot g(x)/\nu(x)$, has kernel
$\Gamma_x$ and image $q^{-1}\Z$: in the basis of the rows of $M$ it is
$(c',c_n)\mapsto c'\cdot\omega(x)+c_n$. The last row of\/ $\widehat M$ completes a basis of the
kernel to a basis of\/ $\Z^n$, so its image generates $q^{-1}\Z$, and it is positive.

(b) The lattices $\Gamma_0\subset\Gamma_\Pi\subset\Gamma_x$ are saturated, so
$\Gamma_x/\Gamma_0\cong\Z^2$ and the class of $\kappa$ is primitive; hence it is completed to
a basis by the class of some $\lambda$. Then $\kappa'\equiv c\kappa+c'\lambda$, where $|c'|$
is the index of the lattice spanned by the classes of $\kappa,\kappa'$, and the quotient is
generated by the class of $\lambda$.
\end{proof}

\subsection{Two arcs in general position}\label{ss:routes-arcs}
We begin the proof of Theorem~\ref{thm:routes}. In this subsection and the next one we
construct the sets $U^\varrho$ and the pads.

\begin{lemma}\label{lem:two-arcs}
There are smooth embeddings $\mathsf c^1,\mathsf c^2:[0,1]\to\cC$ with disjoint images,
$\mathsf c^\varrho(0)\in D_1$, $\mathsf c^\varrho(1)\in D_2$, and open sets $U^1,U^2\subset D$
with $\mathsf c^\varrho([0,1])\subset U^\varrho$, whose closures are compact, contained in $D$
and disjoint, and such that for $\varrho=1,2$:
\begin{enumerate}[label=\textup{(\roman*)},leftmargin=*]
\item $\mathsf c^\varrho$ does not meet $\cB$;
\item $\mathsf c^\varrho$ meets $\cF_*$ in finitely many points
$\mathsf c^\varrho(t)$, $0<t<1$, at which it is transversal to $\cF_*$, and these points lie on
no old wall;
\item $\mathsf c^\varrho$ meets the old walls in finitely many points
$\mathsf c^\varrho(t)$, $0<t<1$; each of them is a regular point $o$ which lies on exactly one
old wall $W_k$, with $\cQ_o(k,k)\ne0$, and $\mathsf c^\varrho$ is transversal to $W_k\cap\cC$
at $o$.
\end{enumerate}
\end{lemma}

\begin{proof}
\emph{Step 1.} The manifold $\cC$ is connected and carries a complete Riemannian metric
\cite{NomizuOzeki61}. By the Hopf--Rinow theorem \cite[\S10]{Milnor63} the points $a_1\ne a_2$
are joined by a geodesic of minimal length, which is a smooth embedded arc $\mathsf c^1$. Its
normal bundle in $\cC$ is trivial and has rank $m-1\ge1$, so $\mathsf c^1$ extends to a smooth
embedding $\Xi$ of\/ $[0,1]\times\Ball$ into $\cC$, where $\Ball\subset\R^{m-1}$ is an open
ball and $\Xi(t,0)=\mathsf c^1(t)$. For a small $y_0\ne0$ the arc
$\mathsf c^2(t)=\Xi(t,y_0)$ is disjoint from $\mathsf c^1$ and has its end points in $D_1$ and
$D_2$. Let $O^1,O^2\subset\cC$ be open neighbourhoods of the two arcs with disjoint compact
closures in $\cC$, and let $U^\varrho=\{\phi^t(p):\ p\in O^\varrho,\ |t|<\delta_1\}$, where
$\phi^t$ is the flow of Lemma~\ref{lem:interval}. For small $\delta_1>0$ these sets have the
required properties.

\emph{Step 2.} We perturb each arc inside $O^\varrho$. Let $\mathsf c$ be one of them,
extended to a slightly larger interval $\mathsf I\supset[0,1]$. Choose smooth vector fields
$X_1,\dots,X_q$ on $\cC$ with compact supports in $O^\varrho$ which span the tangent space of\/
$\cC$ at every point of $\mathsf c([0,1])$, and let $\Upsilon_s$, $s\in\R^q$, be the composition of
their flows at the times $s_1,\dots,s_q$. For small $|s|$ and every $t$ the map
$s\mapsto\Upsilon_s(\mathsf c(t))$ is a submersion. We apply
Lemma~\ref{lem:param-transversal} to the maps $(t,s)\mapsto\Upsilon_s(\mathsf c(t))$ on
$\mathsf I\times\{|s|<s_0\}$, $s\mapsto\Upsilon_s(\mathsf c(0))$ and
$s\mapsto\Upsilon_s(\mathsf c(1))$, and to the following submanifolds of\/ $\cC$:
\begin{itemize}[leftmargin=*]
\item the finitely many submanifolds of dimension at most $m-2$ which cover
$\cB\cap\cC$, and the submanifolds $\cF_*\cap W_k$, $k\in\cK$, of dimension $m-2$
(Proposition~\ref{prop:reference});
\item the hypersurface $\cF_*$;
\item the hypersurfaces $W_k\cap\cC^{\mathrm{reg}}$ of\/ $\cC^{\mathrm{reg}}$, $k\in\cK$, and
their pairwise intersections, which are submanifolds of codimension two because $\gamma$ is a
local diffeomorphism on $\cC^{\mathrm{reg}}$ and no two old rows are proportional.
\end{itemize}
For almost every small $s$ the arc $\Upsilon_s\circ\mathsf c$ avoids the submanifolds of
codimension two, is transversal to those of codimension one, and its end points lie on none of
them. For small $s$ it is still an embedding into $O^\varrho$ with end points in $D_1$, $D_2$.
We replace $\mathsf c$ by such an arc. Then (i) and (ii) hold, and $\mathsf c$ meets the old
walls only at regular points, each on exactly one old wall and with transversal intersection.

The set $\cF_*\cup(\cB\cap\cC)\cup\bigcup_{k\in\cK}W_k$ is closed in $\cC$. Near a point of
$\mathsf c\cap\cF_*$ it coincides with $\cF_*$, and near a point of $\mathsf c\cap W_k$ with
$W_k$; the intersections being transversal, the points of intersection are isolated, hence
finite in number.

\emph{Step 3.} Let $o\in\mathsf c\cap W_k$. By Proposition~\ref{prop:class}(e) the set where
$\cQ(k,k)\ne0$ is dense in $W_k\cap\cC^{\mathrm{reg}}$. Composing $\mathsf c$ with a
diffeomorphism of\/ $\cC$ which is close to the identity, is supported in a small
neighbourhood of $o$ and in a wall chart is a translation of the coordinates $y$ near $o$, we
move the point of intersection to a point where $\cQ(k,k)\ne0$, without affecting the other
properties.
\end{proof}

We fix such arcs and sets. Let $o^\varrho_1,\dots,o^\varrho_{n_\varrho}$ be the points of
$\mathsf c^\varrho$ on the old walls, $o^\varrho_i\in W_{k^\varrho_i}$, and let
$f^\varrho_1,\dots,f^\varrho_{n'_\varrho}$ be its fold points. Since $k^\varrho_i$ is
primitive and $g(o^\varrho_i)\ne0$, there is an integer wall chart $M^\varrho_i$ for
$k^\varrho_i$ near $o^\varrho_i$: complete $k^\varrho_i$ to a basis of\/ $\Z^n$ and take for
the last row, with a suitable sign, a vector of the basis which is not orthogonal to
$g(o^\varrho_i)$. Choosing $\xi_1>0$ and a ball $Y^\varrho_i$ around the $y$-coordinate of
$o^\varrho_i$ small enough we obtain pads $(\cN^\varrho_i,M^\varrho_i,Y^\varrho_i)$ with
\begin{equation}\label{eq:pad-arc}
 \cN^\varrho_i\subset U^\varrho\cap\cC^{\mathrm{reg}},\qquad
 \mathsf c^\varrho\cap\overline{\cN^\varrho_i}\ \text{is an arc which crosses }\{\xi=0\}
 \text{ once},
\end{equation}
and with pairwise disjoint closures which do not contain fold points. Similarly, around each
fold point $f=f^\varrho_i$ we choose an open neighbourhood
$\cN_f\subset U^\varrho\cap\cC$, with closure disjoint from the old walls, from $\cB$ and
from the closures of the pads and of the other sets $\cN_{f'}$, in which $\cF_*$ is a connected
hypersurface with two sides $\cN_f^-$ and $\cN_f^+$, each of them connected, such that
$\mathsf c^\varrho\cap\cN_f$ is an arc passing from $\cN_f^-$ to $\cN_f^+$. For a pad,
$\cN^+$ and $\cN^-$ denote the two sets $\cN\cap\{\xi>0\}$ and $\cN\cap\{\xi<0\}$, the labels
plus and minus being chosen so that $\mathsf c^\varrho$ passes from $\cN^-$ to $\cN^+$
\textup{(}the sign of $\xi$ is fixed by the wall chart\textup{)}. The sets
$U^\varrho$ and the pads are those of
Theorem~\ref{thm:routes}.

From now on $\varepsilon$, the sets $Y'^\varrho_i$, $\cO^\varrho_i$ and the matrices
$\mathsf G^\varrho_i$ are given. We construct first the parts of the routes which pass
through the folds and the old walls, and then join them.

\subsection{Passage through a fold}\label{ss:routes-fold}

\begin{lemma}\label{lem:fold-passage}
Let $f\in\cF_*$ and $\cN_f$ be as above, and let $\mathsf Z$ be a finite set of points and of
lines of\/ $\PP^{n-1}$. There is an edge segment $(\Pi,\seg)$ with $\seg\subset\cN_f$
which contains exactly one fold point $p$, has one end point in $\cN_f^-$ and the other in
$\cN_f^+$, and such that the line $\PP(\Pi)$ is not in $\mathsf Z$ and contains no point of\/
$\mathsf Z$ and no point of intersection of two lines of\/ $\mathsf Z$. Moreover,
$\gamma(p)$ is not a rational point.
\end{lemma}

\begin{proof}
By Lemma~\ref{lem:fold}(c) the image $\gamma(\cF_*\cap\cN_f)$ contains a hypersurface
$\mathsf S$ through $\gamma(f)$, and the lines through $\gamma(f)$ transversal to $\mathsf S$
form a nonempty open set of lines. Rational lines are dense in the space of all lines of\/
$\PP^{n-1}$, and the lines which fail one of the requirements concerning $\mathsf Z$ form a
closed nowhere dense set. Hence there is a rational line $\PP(\Pi)$ satisfying these
requirements and so close to a transversal line through $\gamma(f)$ that it meets $\mathsf S$
transversally at a point $\gamma(p)$, with $p\in\cF_*\cap\cN_f$ close to $f$. By
Lemma~\ref{lem:fold}(d) the plane $\Pi$ is nondegenerate at $p$, and by
Lemma~\ref{lem:edge-fold} a short arc $\seg$ of the edge of\/ $\Pi$ through $p$ crosses
$\cF_*$ transversally at $p$ and consists of regular points otherwise. The point $\gamma(p)$
is not rational by Proposition~\ref{prop:reference}(c).
\end{proof}

\subsection{Passage through an old wall}\label{ss:routes-wall}

\begin{proposition}\label{prop:wall-passage}
Let $(\cN,M,Y)$ be a pad for $k\in\cK$, let $Y'\subset Y$ be open and nonempty, and let
$\mathsf Z$ be a finite set of points and of lines of\/ $\PP^{n-1}$. There is a point
$y_*\in Y'$ with the following properties.
\begin{enumerate}[label=\textup{(\alph*)},leftmargin=*]
\item The line $\ell_*=\{(\xi,\,y_*+\xi\chi(y_*))\}$ of the wall chart, regarded as a line of\/
$\PP^{n-1}$, is not in $\mathsf Z$ and contains no point of\/ $\mathsf Z$ and no point of
intersection of two lines of\/ $\mathsf Z$. The point $(0,y_*)$ of the wall lies on no line
of\/ $\mathsf Z$ which is not contained in the projective hyperplane $\{\xi=0\}$.
\item For every $\varepsilon>0$, every nonempty open set $\cO\subset\R^l$ and every matrix
$\mathsf G$ as in Definition~\ref{def:tolerance} there is an
$(\varepsilon,Y',\cO,\mathsf G)$-admissible integer datum $(V,a,j)$ such that
\[
 |V^{-1}j-y_*|<\varepsilon,\qquad |V^{-1}a+\chi(y_*)|<\varepsilon .
\]
\end{enumerate}
\end{proposition}

Thus the edge $\{y=V^{-1}(j-a\xi)\}$ of the datum is arbitrarily close to the line $\ell_*$,
which crosses the wall at $y_*$ in the direction $(1,\chi(y_*))$; by
Lemma~\ref{lem:wall-block} this is the direction $B$-orthogonal to the wall \textup{(}Figure~\ref{fig:pad}\textup{)}.

\input{figures/fig-pad}

\begin{proof}
\emph{The choice of $y_*$.} Let $\mathsf M$ be the countable set of triples $(M_0,T,q)$, where
$M_0$ is an integer $l\times l$ matrix with $\det M_0\ne0$, $T\ge1$ is an integer and
$q\in\Z^l\setminus\{0\}$. For such a triple and an integer $c$ the set
\[
 \bigl\{y\in Y:\ q\cdot\bigl(T\,M_0\,D\chi(y)\,M_0^{-1}e_1\bigr)=c\bigr\}
\]
is of the form $\{v\cdot D\chi(y)w=c\}$ with $v=TM_0^tq\ne0$ and $w=M_0^{-1}e_1\ne0$, so by
Corollary~\ref{cor:mixing} it is closed in $Y$ and has empty interior. By the same corollary
the set of $y\in Y$ for which the line $\{(\xi,y+\xi\chi(y))\}$ passes through a given point
of\/ $\PP^{n-1}$ is contained in a closed set with empty interior: for a point $(\xi',y')$ of
the chart with $\xi'\ne0$ this is the equation $\chi(y)=(y'-y)/\xi'$, for $\xi'=0$ it is
$y=y'$, and for a point at infinity it prescribes the value of $\chi(y)$ or has no solutions.
Hence the lines $\{(\xi,y+\xi\chi(y))\}$ fail the requirements of the first sentence of (a)
for $y$ in a closed subset of $Y$ with empty interior. A line of\/ $\mathsf Z$ which is not
contained in the projective hyperplane $\{\xi=0\}$ meets it in exactly one point, so the
second sentence of (a) excludes finitely many $y$. By the Baire category theorem there is
$y_*\in Y'$ outside all these sets. Thus (a) holds, and for every $(M_0,T,q)\in\mathsf M$
\begin{equation}\label{eq:alpha}
 q\cdot\alpha\notin\Z,\qquad\text{where }\alpha=\alpha(M_0,T)=T\,M_0\,D\chi(y_*)\,M_0^{-1}e_1 .
\end{equation}

\emph{The matrices.} Let $\varepsilon$, $\cO$ and $\mathsf G$ be given, and let
$\varsigma=\sign(A)$. The symmetric matrices $\varsigma S(y_*)$ and $\mathsf G$ are
nondegenerate and have the same signature, so by the law of inertia there is a real invertible
matrix $M_\R$ with $\varsigma M_\R S(y_*)M_\R^t=\mathsf G$. Approximating $M_\R$ by a rational matrix and
multiplying by a common denominator we obtain an integer matrix $M_0$ with $\det M_0\ne0$ and
a number $\gamma_0>0$ such that
\begin{equation}\label{eq:M0}
 \bigl\|\varsigma\,M_0\,S(y_*)\,M_0^t/\gamma_0-\mathsf G\bigr\|<\varepsilon/2 .
\end{equation}
Let $M_0=P\,\diag(d_1,\dots,d_l)\,R$ be its Smith normal form, with $P,R\in GL(l,\Z)$ and
positive integers $d_i$, and let $T$ be the product of the different primes which divide
$2d_1\cdots d_l$. Let $\mathsf U$ be the $l\times l$ matrix with entries
$\mathsf U_{i,i+1}=1$ and zeros elsewhere. For an integer $s\ge1$ put
\[
 V=V_s=P\bigl(T^s\diag(d_1,\dots,d_l)+\mathsf U\bigr)R=T^sM_0+P\,\mathsf U\,R .
\]
Then $\det V=\pm T^{sl}d_1\cdots d_l\ne0$, and $T^{-s}V\to M_0$, $T^sV^{-1}\to M_0^{-1}$ as
$s\to\infty$.

\emph{Saturation.} We claim that for every $j\in\Z^l$ with $j\equiv Pe_l\pmod T$ the rows of
$(V,-j)$ span a saturated lattice. It suffices to show that the reduction of this matrix
modulo every prime $\mathsf p$ has rank $l$: if\/ $\mathsf p\,x=\sum_ic_i\,(V,-j)_i$ with
$x\in\Z^{l+1}$ and integers $c_i$, then all $c_i$ are divisible by $\mathsf p$, so $x$ is in
the lattice; and an element of finite order in the quotient gives rise to an element of prime
order. If\/ $\mathsf p$ does not divide $T$, it does not divide $\det V$. If\/ $\mathsf p$
divides $T$, then $(V,-j)\equiv P\,(\mathsf UR,-e_l)$ modulo $\mathsf p$; the first $l-1$ rows
of\/ $\mathsf UR$ are the rows $2,\dots,l$ of $R$, which are independent modulo $\mathsf p$,
its last row is zero, and the last row of $(\mathsf UR,-e_l)$ is $(0,-1)$. Hence the rank is
$l$.

\emph{The node and the coupling.} Let $\rho>0$ and $b^\circ$ be such that the ball of radius
$\rho$ around $b^\circ$ lies in $\cO$, and let $\alpha=\alpha(M_0,T)$. By \eqref{eq:alpha} the
sequence $t\alpha$, $t=1,2,\dots$, is equidistributed in the torus $\R^l/\Z^l$: for a
character $\mathsf e_q(x)=\exp(2\pi iq\cdot x)$, $q\ne0$, the averages
$K^{-1}\sum_{t=1}^K\mathsf e_q(t\alpha)$ are sums of geometric progressions with ratio
different from one and tend to zero, and continuous functions are uniformly approximated by
trigonometric polynomials. Hence there is $K$ such that every ball of radius $\rho/4$ in the
torus contains one of the points $t\alpha$, $1\le t\le K$. We fix $K$.

For a given $s$ let $j_0$ be a point of $Pe_l+T\Z^l$ nearest to $Vy_*$, and for
$1\le t\le K$ let $j_t=j_0+tTe_1$ and $y_t=V^{-1}j_t$. Then
\[
 |y_t-y_*|\le\|V^{-1}\|\,\bigl(T\sqrt l+KT\bigr)=O(T^{-s}),
\]
so $y_t\in Y'$ for large $s$. By Taylor's formula at $y_0=V^{-1}j_0$,
\[
 V\chi(y_t)=V\chi(y_0)+t\,T\,V\,D\chi(y_0)\,V^{-1}e_1+O\bigl(\|V\|\,\|V^{-1}\|^2\bigr)
 =V\chi(y_0)+t\,\alpha+o(1)
\]
as $s\to\infty$, uniformly in $t\le K$, because
$V\,D\chi(y_0)\,V^{-1}\to M_0\,D\chi(y_*)\,M_0^{-1}$. By the choice of $K$ there are
$t\in\{1,\dots,K\}$ and $a\in\Z^l$ such that $|a+V\chi(y_0)+t\alpha-b^\circ|<\rho/4$. For
large $s$ the datum $(V,a,j)$ with $j=j_t$ then satisfies $|b-b^\circ|<\rho/2$, where
$b=a+V\chi(y_t)$; thus \ref{W1}--\ref{W3} hold. Since $b$ is bounded,
$V^{-1}a=V^{-1}b-\chi(y_t)\to-\chi(y_*)$.

\emph{The scale.} Let $d=T^{2s}\gamma_0$. Then
$\varsigma VS(y_t)V^t/d\to\varsigma M_0S(y_*)M_0^t/\gamma_0$ and $|A(y_t)|/d\to0$ as
$s\to\infty$, and \ref{W4} follows from \eqref{eq:M0}.
\end{proof}

\begin{corollary}\label{cor:wall-segment}
In the situation of Proposition~\ref{prop:wall-passage} there are $\xi_2\in(0,\xi_1)$ and
$\varepsilon_0>0$, depending on $y_*$, such that for $\varepsilon<\varepsilon_0$ the arc
\[
 \seg=\bigl\{(\xi,\,V^{-1}(j-a\,\xi)):\ |\xi|\le\xi_2\bigr\}\subset\cN
\]
is, together with the plane $\Pi$ of the datum, an ordinary edge segment. Its end points lie
in $\cN^-$ and $\cN^+$, its only point on the old walls is the node $x$, and
$\Gamma_x=\Z k\oplus\Gamma_\Pi$. If\/ $n=3$, $\varepsilon<\frac12|\mathsf G|$ and
$\cO\subset(-\frac18,\frac18)\setminus\{0\}$, then the pair $(k,r_1)$ satisfies the node
condition \eqref{eq:node} at $x$.
\end{corollary}

\begin{proof}
By Lemma~\ref{lem:wall-block}, $B(u_*,u_*)=1/A\ne0$ at the point $(0,y_*)$ for
$u_*=(1,\chi(y_*))$. Hence there are $\xi_2$ and a neighbourhood of $u_*$ such that the
segment $\{(\xi,y_*+\xi\chi(y_*)):\ |\xi|\le\xi_2\}$ lies in $\omega(\cN)$ and every direction
in this neighbourhood is non-isotropic at all points of\/ $\cN$ sufficiently close to this
segment. For small $\varepsilon$ the direction $(1,-V^{-1}a)$ of $\seg$ and the arc $\seg$
itself are in these neighbourhoods, and $\seg$ is an ordinary edge segment by
Lemma~\ref{lem:datum}(b) and Lemma~\ref{lem:nonisotropic}. The pad meets no old wall other
than $W_k=\{\xi=0\}$, and $\Gamma_x$ is given by Lemma~\ref{lem:datum}(a). For $n=3$ the
matrix \eqref{eq:wall-node-form} is
$\bigl(\begin{smallmatrix}A&Ab\\ Ab&V^2S+Ab^2\end{smallmatrix}\bigr)$, so in
\eqref{eq:node} we have, up to the factor $\nu$, the numbers $A$, $b$ and $C=V^2S+Ab^2$, with
$C-Ab^2=V^2S$. By \ref{W4}, $|V^2S|/d>|\mathsf G|-\varepsilon>\varepsilon$ and
$|A|b^2/d<\varepsilon/64$, so $C$ and $C-Ab^2$ have the same sign.
\end{proof}

\subsection{The pinned segments}\label{ss:routes-pinned}
We now choose, one after another, for all the fold points $f^\varrho_i$ and all the pads of
both arcs, an edge segment by Lemma~\ref{lem:fold-passage}, respectively by
Proposition~\ref{prop:wall-passage} and Corollary~\ref{cor:wall-segment} with the given
tolerances. At each step $\mathsf Z$ consists of the lines of the segments already chosen and
of the points $\gamma(p)$, where $p$ runs over the fold points and the old-wall nodes of these
segments. An integer datum which is admissible for some $\varepsilon$ is admissible for every
larger $\varepsilon$; hence we may decrease $\varepsilon$ whenever this is convenient. In the
case of a pad we use this twice. First, the line $\PP(\Pi)$ of the datum tends to the line
$\ell_*$ as $\varepsilon\to0$, and the requirements of the first sentence of
Proposition~\ref{prop:wall-passage}\textup{(a)} are open conditions on a line; hence for small
$\varepsilon$ they hold for $\PP(\Pi)$ as well. Second, a line $\PP(\Pi')$ already chosen is
not contained in the projective hyperplane $\{\xi=0\}$ of the wall: otherwise $k$ would
belong to $\Gamma_{\Pi'}$, and the corresponding pinned segment would lie in $W_k$, whereas it
lies in a set $\cN_f$, which does not meet the old walls, or in a pad, where it has at most
one point on $W_k$. Hence, by the second sentence of
Proposition~\ref{prop:wall-passage}\textup{(a)}, the point $(0,y_*)$ of the wall does not lie
on the lines already chosen, and then for small $\varepsilon$ the node $(0,V^{-1}j)$ does not
lie on them either.

We obtain finitely many edge segments $(\Pi^*_\iota,\seg^*_\iota)$, called \emph{pinned
segments}, each contained in one of the sets $\cN_f$ or $\cN^\varrho_i$. Each of them contains
exactly one \emph{special point} $p_\iota$ in its interior, a fold point or an old-wall node;
its other points are regular and lie on no old wall; and its end points lie on the two sides
$\cN^\pm$ of the corresponding set. We fix points $x_\iota^\pm\in\seg^*_\iota\cap\cN^\pm$
different from the end points. The lines $\PP(\Pi^*_\iota)$ are pairwise different, no three of
them pass through one point, and none of them contains a point $\gamma(p_{\iota'})$ with
$\iota'\ne\iota$: for a fold point this holds because $\gamma(p_{\iota'})$ is not rational,
while a common point of two different rational lines is rational.

Let
\[
 \cC^{\mathrm{free}}=\cC^{\mathrm{reg}}\setminus\bigcup_{k\in\cK}W_k .
\]
For each $\varrho$ the arc $\mathsf c^\varrho$ meets the complement of\/
$\cC^{\mathrm{free}}$ only at the points $f^\varrho_i$ and $o^\varrho_i$. Following
$\mathsf c^\varrho$ and using that the sets $\cN^\pm$ are connected and contained in
$\cC^{\mathrm{free}}$, we obtain paths in $U^\varrho\cap\cC^{\mathrm{free}}$ which join,
in the order in which $\mathsf c^\varrho$ passes through the sets $\cN_f$ and the pads that
contain the pinned segments,
\[
 \mathsf c^\varrho(0)\ \text{to}\ x^-_{\iota_1},\qquad x^+_{\iota_1}\ \text{to}\ x^-_{\iota_2},
 \qquad\dots,\qquad x^+_{\iota_q}\ \text{to}\ \mathsf c^\varrho(1) .
\]
We call them the \emph{connecting paths} \textup{(}Figure~\ref{fig:route-construction}\textup{)}. It remains to replace each connecting path by a
chain of ordinary edge segments, so that together with the pinned segments they form routes
with the properties stated in Theorem~\ref{thm:routes}. This is done differently for $n\ge4$
and for $n=3$.

\input{figures/fig-route-construction}

\subsection{Free connections for \texorpdfstring{$n\ge4$}{n>=4}}\label{ss:routes-four}
Let $n\ge4$, so that $m\ge3$.

\begin{lemma}\label{lem:orthogonal-list}
Let $B$ be a nondegenerate symmetric bilinear form on $\R^m$, $m\ge3$, and let $u,v$ be
non-isotropic vectors. There are non-isotropic vectors $x,w,y$ such that in the list
$u,x,w,y,v$ any two neighbours are $B$-orthogonal and linearly independent.
\end{lemma}

\begin{proof}
Each of the three conditions
\[
 B(w,w)\ne0,\qquad B(u,u)B(w,w)\ne B(u,w)^2,\qquad B(v,v)B(w,w)\ne B(v,w)^2
\]
is satisfied by some vector $w$; for the second one take a non-isotropic vector of the
nondegenerate space $u^\perp$. Hence the product of the three polynomials is not identically
zero, and there is $w$ satisfying all of them. Then the planes spanned by $u,w$ and by $w,v$ are
nondegenerate, their $B$-orthogonal complements are nondegenerate and of positive dimension,
and we take for $x$ and $y$ non-isotropic vectors of these complements.
\end{proof}

A \emph{chain} is a sequence of points $x_0,\dots,x_r$ of\/ $\cC^{\mathrm{free}}$ together with
frequency boxes $(\cN_i,M_i)$, $1\le i\le r$, such that $x_{i-1},x_i\in\cN_i$; its
\emph{segments} are $\seg_i=[x_{i-1},x_i]_{\cN_i}$. We denote by $u_i$ the direction of
$\seg_i$; at the point $x_i$ the directions $u_i$ and $u_{i+1}$ are compared in one chart.

\begin{lemma}\label{lem:initial-chain}
Let $\mathsf c:[0,1]\to\cC^{\mathrm{free}}$ be a path, let $\cV$ be a neighbourhood of its
image, and let non-isotropic directions $u_*$ at $\mathsf c(0)$ and $u_{**}$ at $\mathsf c(1)$
be given. There is a chain $x_0=\mathsf c(0),x_1,\dots,x_r=\mathsf c(1)$ in $\cV$ with
$r\ge4$ such that every direction $u_i$ is non-isotropic at all points of $\seg_i$, and
\[
 R(u_i,u_{i+1})<\tfrac1{16}\quad\text{at }x_i\qquad(0\le i\le r),
\]
where $u_0=u_*$ and $u_{r+1}=u_{**}$.
\end{lemma}

\begin{proof}
Every point $x\in\cC^{\mathrm{free}}$ has a frequency box $(\cN_x,M_x)$ in $\cV$ with the
following property: there is a basis $f_1,\dots,f_m$ of\/ $\R^m$ such that $\omega(\cN_x)$ is a
parallelepiped with edges parallel to the $f_i$, every $f_i$ is non-isotropic at all points of\/
$\cN_x$, and $R(f_i,f_{i'})<\frac1{16}$ on $\cN_x$ for $i\ne i'$. Indeed, take a basis which is
orthogonal for the form $B$ at $x$ and a sufficiently small parallelepiped. Choose a partition
$0=t_0<\dots<t_K=1$ such that each $\mathsf c([t_{s-1},t_s])$ lies in one of these boxes, and
join $\mathsf c(t_{s-1})$ to $\mathsf c(t_s)$ in this box by straight segments which are
successively parallel to $f_1,\dots,f_m$, omitting the segments of zero length. Consecutive
segments in one box have directions $\pm f_i$, $\pm f_{i'}$ with $i\ne i'$.

At a point $z=\mathsf c(t_s)$, $0\le s\le K$, let $u$ be the direction of the segment which
arrives at $z$ \textup{(}or $u=u_*$ if $s=0$\textup{)} and $v$ the direction of the segment
which leaves $z$ \textup{(}or $v=u_{**}$ if $s=K$\textup{)}, both expressed in one chart at
$z$. Let $u,x,w,y,v$ be the list of Lemma~\ref{lem:orthogonal-list} for the form $B$ at $z$.
We insert at $z$ a closed polygon whose sides are straight segments with the successive
directions
\[
 x,w,y,v,y,w,x,u,x,w,y,v,y,w,x,u,x,w,y
\]
up to nonzero factors. Any two consecutive directions in the sequence
$u,x,w,\dots,w,y,v$ are neighbours in the list. Each of the five directions occurs at least
twice among the sides, so the factors can be chosen different from zero and with zero sum for
each direction, and the polygon is closed. If the polygon is small enough, all its sides are
non-isotropic along their length and $R<\frac1{16}$ at all its vertices and at $z$ with
respect to the adjacent segments, because $R=0$ for neighbours of the list at the point $z$.
\end{proof}

\begin{proposition}\label{prop:connection-four}
Let $n\ge4$. Let $\mathsf c$ be a connecting path from $x^+_\iota$ to $x^-_{\iota'}$
\textup{(}or from $\mathsf c^\varrho(0)$, or to $\mathsf c^\varrho(1)$\textup{)}, let $\cV$ be
a neighbourhood of its image in $U^\varrho\cap\cC^{\mathrm{free}}$, and let $\mathsf S$ be a
finite set of ordinary edge segments and of pinned segments, containing
$\seg^*_\iota$ and $\seg^*_{\iota'}$. Then there are ordinary edge segments
$(\Pi_i,\seg_i)$, $1\le i\le r$, with $\seg_i\subset\cV$, such that:
\begin{enumerate}[label=\textup{(\roman*)},leftmargin=*]
\item $\seg_i$ joins $x_{i-1}$ to $x_i$, where $x_0$ is a regular point of
$\seg^*_\iota\cap\cN^+$ and $x_r$ is a regular point of $\seg^*_{\iota'}\cap\cN^-$
\textup{(}respectively $x_0\in D_1$, $x_r\in D_2$\textup{)};
\item $\seg_i\cap\seg_{i+1}=\{x_i\}$, $\seg_i\cap\seg_j=\varnothing$ for $|i-j|\ge2$,
$\seg_1\cap\seg^*_\iota=\{x_0\}$, $\seg_r\cap\seg^*_{\iota'}=\{x_r\}$, and all the
other intersections of the $\seg_i$ with the segments of\/ $\mathsf S$ are empty;
\item at each of the points $x_0,\dots,x_r$ which is not an end point of a route the
directions $u,u'$ of the two edge segments meeting there are non-isotropic and satisfy
$0<R(u,u')<\frac18$.
\end{enumerate}
\end{proposition}

\begin{proof}
Let $u_*$ and $u_{**}$ be the directions of the pinned segments at the end points of
$\mathsf c$ \textup{(}or arbitrary non-isotropic directions, at an end point of a
route\textup{)}, and take the chain of Lemma~\ref{lem:initial-chain}. We vary its vertices:
$x_1,\dots,x_{r-1}$ in small balls, and $x_0$, $x_r$ in small arcs of the pinned segments
\textup{(}respectively in small balls\textup{)}. Let $\mathsf P$ be the product of these
domains. The requirements that all segments stay in their boxes and in $\cV$, that the
directions be non-isotropic along the segments, and that $R<\frac18$ at the vertices are
satisfied in the whole of\/ $\mathsf P$ if the domains are small enough. We claim that each of
the following conditions fails only on a closed subset of\/ $\mathsf P$ with empty interior.
\begin{enumerate}[label=\textup{(\arabic*)},leftmargin=*]
\item $B(u,u')\ne0$ at each $x_i$ which is not an end point of a route, for the directions
$u,u'$ of the two segments meeting at $x_i$.
\item For $|i-j|\ge2$ the projective lines through $\gamma(x_{i-1}),\gamma(x_i)$ and through
$\gamma(x_{j-1}),\gamma(x_j)$ do not meet.
\item The line through $\gamma(x_{i-1}),\gamma(x_i)$ does not meet the line of any segment of\/
$\mathsf S$, with the following exceptions: for $i=1$ the line of $\seg^*_\iota$, which it
meets only at $\gamma(x_0)$, and for $i=r$ the line of $\seg^*_{\iota'}$, which it meets only
at $\gamma(x_r)$.
\end{enumerate}
Each condition is the nonvanishing of analytic functions on the connected set $\mathsf P$, so
it suffices to show that it holds somewhere. In (1), with $x_i$ and one neighbouring vertex
fixed, the equation $B(u,u')=0$ confines the other neighbour to a hyperplane; one of the two
neighbours varies in a ball, because $r\ge4$. In (2) and (3) two lines of\/ $\PP^m$ are
involved; they meet if and only if four points spanning them lie in a projective plane. Since
$m\ge3$ and each of the lines through $\gamma(x_{i-1}),\gamma(x_i)$ has an end point which
varies in a ball, while the two varying end points can be taken different because $r\ge4$,
this fails for a suitable position of the vertices. In the exceptional cases of (3) the two
lines are different as soon as $x_1$, respectively $x_{r-1}$, is not on the pinned line.

Consequently there is an open subset of\/ $\mathsf P$ in which all the conditions hold, and
in it we choose a point all of whose vertices have rational frequencies; on the pinned
segments, which lie on rational lines, such points are dense as well. The segments
$\seg_i$ are then ordinary edge segments. Two of them, or one of them and a segment of\/
$\mathsf S$, can intersect only if the corresponding projective lines meet; in the cases
allowed by (2) and (3) the lines meet in one point, whose only preimage on the straight
segment $\seg_1$, respectively $\seg_r$ or $\seg_i\cap\seg_{i+1}$, is the common
vertex. This gives (ii), and (iii) follows from (1) and $R<\frac18$.
\end{proof}

\begin{proof}[Proof of Theorem~\ref{thm:routes} for $n\ge4$]
We apply Proposition~\ref{prop:connection-four} successively to all the connecting paths of
both arcs, each time with $\mathsf S$ consisting of the pinned segments and of the edge
segments already constructed. For each $\varrho$ the edge segments obtained from the
connecting paths of\/ $\mathsf c^\varrho$, together with the parts of the pinned segments
between the points where they are joined, form after renumbering a route
$\mathfrak r^\varrho$ in $U^\varrho$: \ref{R1} follows from (ii) and from the fact that the
pinned segments lie in disjoint sets; \ref{R2} holds because the turns are at points of\/
$\cC^{\mathrm{free}}$ and the directions there are different; \ref{R3} and \ref{R4} hold
because the only points of the route outside $\cC^{\mathrm{free}}$ are the special points of
the pinned segments. Assertion (a) follows from Proposition~\ref{prop:wall-passage} and
Corollary~\ref{cor:wall-segment}, (b) from (iii) and Lemma~\ref{lem:turn}(c), and (c) from
Proposition~\ref{prop:reference}(c).
\end{proof}

\subsection{Free connections for \texorpdfstring{$n=3$}{n=3}}\label{ss:routes-three}
Let $n=3$. Now $m=2$, $l=1$, the frequency directions form the projective plane $\PP^2$, a
rational plane $\Pi$ is determined by the primitive vector $\kappa$, unique up to sign, which
spans $\Gamma_\Pi$, and the edge set of\/ $\Pi$ is the wall of $\kappa$. We call $\kappa$ the
\emph{row} of the line $\PP(\Pi)$. In the plane the lines carrying two segments always meet,
and a route cannot be put in general position as for $n\ge4$. Instead we construct for both
arcs a network of segments in which \emph{every} point where two segments meet satisfies the
node condition, with seniority determined by the lengths of the rows, and then choose routes
inside the networks.

For a regular point $z$ and a line $\ell\ni\gamma(z)$ which is non-isotropic at $z$ let
$\hat\kappa_\ell(z)$ be a unit vector of $T_z$ orthogonal to the plane of $\ell$; if $\ell$ is
rational with row $\kappa$, then $\hat\kappa_\ell(z)=\pm\kappa/|\kappa|$. By
Lemma~\ref{lem:turn}(d),(e),
\begin{equation}\label{eq:unit-rows}
 \cQ_z(\hat\kappa_\ell,\hat\kappa_\ell)\ne0,\qquad
 \cQ_z(\hat\kappa_\ell,\hat\kappa_{\ell'})\ne0\iff B(u,u')\ne0
\end{equation}
for two such lines with directions $u,u'$. A point $z$ at which two segments with rows
$\kappa\ne\pm\kappa'$ meet is called a \emph{meeting}; it is \emph{bad} if $h_{zz}$ is
indefinite at $z$ and $\cQ_z(\kappa,\kappa)$, $\cQ_z(\kappa',\kappa')$ have the same sign.

\subsubsection*{Step 1: initial chains} For each connecting path we construct a chain as in
the proof of Lemma~\ref{lem:initial-chain}, with boxes in a neighbourhood of the path
contained in $U^\varrho\cap\cC^{\mathrm{free}}$, requiring only that the directions of the
segments be non-isotropic along the segments and that consecutive segments, as well as the
first and the last segment and the adjacent pinned segments, have different directions. In
each box we
use two non-isotropic directions $f_1,f_2$, and at each point $\mathsf c(t_s)$ we insert a
small parallelogram whose sides have two non-isotropic directions different from each other
and from the directions of the two adjacent segments. Thus between two pinned segments there
are at least four segments of the chain.

We extend each segment $\seg_i$ of the chains slightly beyond its end points to a straight
segment $\hat\seg_i\supset\seg_i$ in its box. Let $\ell_i\subset\PP^2$ be the line of
$\hat\seg_i$. From now on the lines $\ell_i$ are the parameters: for lines $\ell'_i$ close to
$\ell_i$ the vertex $x_i$ is replaced by the point near $x_i$ of the same boxes whose frequency
direction is $\ell'_i\cap\ell'_{i+1}$ \textup{(}at a junction with a pinned segment, the point
of the pinned segment with frequency direction in $\ell'_1$, respectively $\ell'_r$; at an end
point of a route, the point whose frequency direction is the intersection of $\ell'_1$,
respectively $\ell'_r$, with a fixed line transversal to it\textup{)}, and $\hat\seg_i$ by the
straight segment on $\ell'_i$ between the new vertices, extended as before. The segments
$\hat\seg_i$ are called \emph{free carriers}; the pinned segments are also regarded as
carriers. We consider the carriers of both arcs together.

\subsubsection*{Step 2: general position} For an open dense set of configurations of the
lines $\ell_i$ near the initial one, and after a small change of the lengths of the
extensions, the following holds.
\begin{enumerate}[label=\textup{(G\arabic*)},leftmargin=*]
\item\label{G1} Different carriers have different lines, no three of the lines of the
carriers pass through one point, and for the special point $p_\iota$ of every pinned segment
the only line of a carrier which contains $\gamma(p_\iota)$ is the line of this pinned segment.
\item\label{G2} No end point of a carrier lies on another carrier.
\item\label{G3} At every point $z$ which lies on two carriers, with directions $u,u'$, we have
$B(u,u')\ne0$.
\end{enumerate}
Indeed, \ref{G1} excludes a proper algebraic subset of the configurations, since the pinned
lines already have these properties, and \ref{G2} is achieved by changing the extensions.
Under \ref{G1}, two different carriers have at most one common point: their lines have exactly
one common point, two pinned segments do not meet, and $\gamma$ is injective on the other
carriers, which are straight segments in frequency boxes. Thus the set of meetings is finite;
every meeting is a regular point which lies on exactly two carriers, on no old wall, and at
which the carriers cross transversally. By \ref{G2} the meetings persist, and no new meetings
appear, under small changes of the lines. One of the two carriers at a meeting $z$ is free; rotating its line
about $\gamma(z)$ we change $u$ without changing $z$ and $u'$, so the analytic condition
\ref{G3} does not fail identically.

We fix a configuration with \ref{G1}--\ref{G3} and a compact neighbourhood $\mathsf L$ of it in
the space of configurations in which \ref{G1}--\ref{G3} hold, the carriers stay in their boxes
with non-isotropic directions, and the meetings depend continuously on the configuration. By
compactness and \eqref{eq:unit-rows} there are constants $c_1,C_1>0$ such that for every
configuration in $\mathsf L$ and every meeting $z$ of carriers with lines $\ell,\ell'$
\begin{equation}\label{eq:row-bounds}
 |\cQ_z(\hat\kappa_\ell,\hat\kappa_\ell)|\ge c_1,\qquad
 |\cQ_z(\hat\kappa_\ell,\hat\kappa_{\ell'})|\le C_1 .
\end{equation}

\subsubsection*{Step 3: rational lines and seniority} The rational lines whose rows are longer
than a given bound are dense in the space of lines, because only finitely many primitive
vectors have bounded length. We number the free carriers and replace their lines one after
another by rational lines, staying in $\mathsf L$, so that the row $\kappa$ of each of them
satisfies
\begin{equation}\label{eq:longer}
 |\kappa|>\frac{8\,C_1}{c_1}\,|\kappa'|
\end{equation}
for the rows $\kappa'$ of all the pinned segments and of all the free carriers treated before.
We declare the rows treated later senior to those treated earlier, all of them senior to the
rows of the pinned segments, and the old rows senior to all of these. The order among the old
rows, and among the rows of the pinned segments, is chosen arbitrarily; it plays no role,
because two pinned segments do not meet and the carriers meet the old walls only at the
old-wall nodes. No row of a carrier is an old row, because the carriers do not lie in the old
walls. If $z$ is a meeting of
carriers with rows $\kappa$ \textup{(}senior\textup{)} and $\kappa'$, then by
\eqref{eq:row-bounds}, \eqref{eq:longer} and \ref{G3}
\[
 0<|b|=\frac{|\cQ_z(\kappa,\kappa')|}{|\cQ_z(\kappa,\kappa)|}
 \le\frac{C_1|\kappa'|}{c_1|\kappa|}<\frac18 .
\]
By Lemma~\ref{lem:turn}(d) the pair $(\kappa,\kappa')$ satisfies the node condition at $z$
unless the meeting is bad.

\subsubsection*{Step 4: removing the bad meetings} Let $z$ be a bad meeting of carriers
$\mathsf u,\mathsf v$ with directions $u,v$. Choose a closed disc $\mathsf d$ around $z$ in a
frequency box, so small that it lies in $U^\varrho\cap\cC^{\mathrm{free}}$, meets no carrier
other than $\mathsf u,\mathsf v$, contains no end point of a carrier, no special point of a
pinned segment and no other meeting, and the discs of different bad meetings are disjoint. Since $B$ is indefinite at $z$ and $B(u,u)$, $B(v,v)$ have the same sign
\textup{(}Lemma~\ref{lem:turn}(d)\textup{)}, there is a direction $u_c$ with
\[
 B(u_c,u_c)B(u,u)<0,\qquad B(u_c,u)\ne0,\qquad B(u_c,v)\ne0
\]
at $z$. In the chart, the two lines with direction $u_c$ at small distances from $\gamma(z)$ on
its two sides cross $\mathsf u$ and $\mathsf v$ inside $\mathsf d$, on the two sides of $z$.
We approximate them by rational lines $\ell_{c+}$, $\ell_{c-}$ whose rows are longer, in the
sense of \eqref{eq:longer} with the constants of the disc, than all the rows chosen so far;
which keep the displayed inequalities at their meetings with $\mathsf u$ and $\mathsf v$ and
the order of these meetings on $\mathsf u$ and on $\mathsf v$; and which satisfy \ref{G1} with
respect to all the lines chosen so far. The arcs of these two lines between $\mathsf u$ and
$\mathsf v$ in $\mathsf d$, slightly extended, are new carriers, the \emph{connectors}; their
rows are declared senior to all the rows of carriers chosen before. Finally we remove from
$\mathsf v$ an open arc which contains $z$ and whose closure lies strictly between the
meetings of\/ $\mathsf v$ with the two connectors. The two remaining parts of\/ $\mathsf v$
are carriers with the same row, and \ref{G2} still holds: no meeting is an end point of a
carrier. These two parts also have the same line, so after Step~4 the first clause of
\ref{G1} holds in the following weaker form: two different carriers with the same line are
disjoint parts of one carrier of Step~3. The other two clauses of \ref{G1} concern the set of
the lines of the carriers, and they hold with the connectors included, because the lines of
the connectors satisfy \ref{G1} with respect to all the lines chosen before them. In this
form \ref{G1} is used below; in particular two different carriers still have at most one
common point, and every meeting lies on exactly two carriers.

After this operation \textup{(}Figure~\ref{fig:bad-meeting}\textup{)} the disc $\mathsf d$ contains four meetings, of a connector with
$\mathsf u$ or with a part of\/ $\mathsf v$. At each of them the two squares have opposite
signs and $0<|b|<\frac18$, so the node condition holds with the connector row as the senior
one. Outside the discs nothing has changed. Having done this for all the bad meetings, we
obtain for each $\varrho$ a set $\mathfrak N^\varrho\subset U^\varrho\cap\cC$, the union of
finitely many carriers, in which every meeting satisfies the node condition for the pair
\textup{(}senior row, junior row\textup{)}. The set $\mathfrak N^\varrho$ is connected: the
carriers of the initial chains were joined through their meetings, and when the arc of\/
$\mathsf v$ through a bad meeting is removed, both remaining parts of\/ $\mathsf v$ stay joined
to $\mathsf u$ by the connectors. It contains a point of $D_1$ and a point of $D_2$.

\input{figures/fig-bad-meeting}

\subsubsection*{Step 5: the routes} The set $\mathfrak N^\varrho$ is a finite connected graph
whose vertices are the meetings and the end points of the carriers. Let $\mathfrak r^\varrho$
be a simple path in this graph from a vertex in $D_1$ to a vertex in $D_2$. It is a
succession of arcs of carriers; we unite consecutive arcs lying on one carrier, and obtain
edge segments $(\Pi_i,\seg_i)$ whose common end points are meetings at which the path turns
from one carrier to another. By \ref{G2} a meeting is an interior point of both carriers
through it. Hence for each $i$ there is an arc $\hat\seg_i\supset\seg_i$ of the carrier of
$\seg_i$ which continues $\seg_i$ beyond each of its end points that is a turn, by a short arc
containing no meeting and no special point of a pinned segment; this is possible because a
turn is a meeting, hence lies in $\cC^{\mathrm{free}}$, at a positive distance from the
finitely many special points and from the other meetings. We take these added arcs so short
that moreover $\hat\seg_i\cap\hat\seg_j=\seg_i\cap\seg_j$ for any two different segments
$\seg_i,\seg_j$ of the two routes. This is possible: if the carriers of $\seg_i$ and $\seg_j$
have different rows, then a common point of $\hat\seg_i$ and $\hat\seg_j$ is a meeting, hence
lies in $\seg_i\cap\seg_j$; if they have the same row, then these carriers coincide or are
disjoint, and $\seg_i\cap\seg_j=\varnothing$, because consecutive segments of a route lie on
carriers with different rows, a route is a simple path, and the two routes lie in the disjoint
sets $U^1$ and $U^2$; in this case short added arcs keep $\hat\seg_i$ and $\hat\seg_j$
disjoint.

\begin{proof}[Proof of Theorem~\ref{thm:routes} for $n=3$]
The path is simple, which gives \ref{R1}. Its turns are meetings, hence regular points on no
old wall, at which the two lines are different; this is \ref{R2}. The only points of
$\mathfrak N^\varrho$ which are not in $\cC^{\mathrm{free}}$ are the special points of the
pinned segments; they are not meetings by \ref{G1}, so they lie in the interiors of the
segments $\seg_i$, and \ref{R3}, \ref{R4} follow from the properties of the pinned segments.
Assertion (a) follows from Proposition~\ref{prop:wall-passage} and
Corollary~\ref{cor:wall-segment}, and (c) from Proposition~\ref{prop:reference}(c). The
seniority has been defined in Steps~3 and~4, and the node condition holds at all meetings by
Step~4 and at the old-wall nodes by Corollary~\ref{cor:wall-segment}; this proves (b) and the
first part of (d).

For the last part of (d) we use the arcs $\hat\seg_i$ of Step~5. Recall that every element of\/
$\cK_{\mathrm{new}}$ is the row of the line of a carrier, that an element of\/
$\cK_{\mathrm{new}}$ is resonant at a point $x$ if and only if its line passes through
$\gamma(x)$, and that the points of the carriers which are not special points of pinned
segments lie in $\cC^{\mathrm{free}}$.

(i) The added arcs $\hat\seg_i\setminus\seg_i$ contain no special point, so they lie in
$\cC^{\mathrm{free}}$. The equality $\hat\seg_i\cap\hat\seg_j=\seg_i\cap\seg_j$ holds by the
choice in Step~5. By \ref{R1}, \ref{R2} two different segments of one route are disjoint or
have a common end point, which is a free turn, and segments of different routes are disjoint,
because $U^1$ and $U^2$ are disjoint.

(ii) An old-wall node $x$ is not in $\cC^{\mathrm{free}}$, so it is the special point
$p_\iota$ of a pinned segment in a pad; by \ref{G1} the only line of a carrier which passes
through $\gamma(x)$ is the line of this pinned segment, so this line is the line of the
segment of the route through $x$, and $x$ lies on exactly one old wall by \ref{R4}. A free turn
is a meeting; it lies on no old wall by \ref{R2}, and by \ref{G1} exactly two lines of carriers
pass through its frequency direction, those of the two segments meeting there. Finally, by
\ref{R4} and (i) the arcs $\hat\seg$ meet the old walls only at the old-wall nodes.

(iii) Let $\kappa\in\cK_{\mathrm{new}}$, with line $\ell$. If $x\in F_\kappa$ lies on an arc
$\hat\seg$ with row $\kappa'\ne\pm\kappa$ and line $\ell'$, then $\gamma(x)$ is the point
$\ell\cap\ell'$, and $\hat\seg$, being an arc of a carrier, contains at most two such points;
hence $F_\kappa$ is finite. If $x\in F_\kappa$ were a free turn or an old-wall node, then by
(ii) the row $\kappa$, which is resonant at $x$ and is not an old row, would be the row of a
segment through $x$, and $x$ would belong to $C_\kappa$. If $x$ were a fold point of a segment
with row $\kappa''$, then $\kappa\in\Gamma_x=\Z\kappa''$ by (c), and again $x\in C_\kappa$.
By (i) the points of the arcs $\hat\seg$ which are not regular are fold points of the
segments; hence the points of $F_\kappa$ are regular. A point $x\in F_\kappa$ is not a free
turn, so by (i) it lies on exactly one of the arcs $\hat\seg$; let $\kappa'$ be its row. Then
$\gamma(x)$ lies on the lines of $\kappa$ and $\kappa'$, by \ref{G1} on no third line of a
carrier, and by (ii) no old row is resonant at $x$.
\end{proof}

\subsection{Continuation in the energy}\label{ss:routes-energy}
The routes have been constructed on the level $E_*$. They extend to the nearby levels with the
same integer data.

\begin{proposition}\label{prop:continuation}
Let $\mathfrak r=(\Pi_i,\seg_i)_{1\le i\le r}$ be one of the routes of
Theorem~\ref{thm:routes}, in the set $U=U^\varrho$. There are an open interval
$\cI\ni E_*$ and analytic arcs $\seg_i(E)\subset U\cap\Lambda_E$, $E\in\cI$, depending
analytically on $E$, with $\seg_i(E_*)=\seg_i$, such that for every $E\in\cI$:
\begin{enumerate}[label=\textup{(\alph*)},leftmargin=*]
\item $\seg_i(E)$ lies in the edge set of\/ $\Pi_i$ on the level $E$, the plane $\Pi_i$ is
nondegenerate at its points, and the arcs $\seg_i(E)$ satisfy \ref{R1}--\ref{R4} with $\cC$
replaced by $N_E$;
\item the nodes $x(E)$ of the continued route are regular points with
$\gamma(x(E))=\gamma(x(E_*))$; thus the resonance modules of the nodes and the active rows do
not depend on $E$, the node conditions hold for all $E\in\cI$, and so do the conditions
\ref{W1}--\ref{W4} with the same integer data, in which $A$, $\chi$ and $S$ are evaluated in
the same wall chart at the continued node;
\item every fold point $p$ of $\seg_i$ continues to a unique fold point $p(E)$ of
$\seg_i(E)$, and its fold frequency $\omega_f(E)$ in an adapted clock chart satisfies
$\omega_f'\ne0$;
\item for $n=3$ the arcs $\hat\seg$ of Theorem~\ref{thm:routes}\textup{(d)} continue in the
same way to arcs $\hat\seg(E)$; every point of the sets $F_\kappa$ continues to a regular
point of these arcs with the same frequency direction, and no other point of the arcs
$\hat\seg(E)$ outside the continuation of $C_\kappa$ is resonant for $\kappa$. Moreover, the
assertions \textup{(i)}--\textup{(iii)} of Theorem~\ref{thm:routes}\textup{(d)} hold on the
level $E$ for the continued arcs, nodes and fold points and for the continued points of the
sets $F_\kappa$.
\end{enumerate}
\end{proposition}

\begin{proof}
Near a regular point of the level $E_*$ the pair $(E,\gamma)$ is a coordinate system on $D$.
Hence, near each of its regular points, an edge segment $\seg_i$ continues to the levels $E$
close to $E_*$ as the set of the points of the level $E$ with the same images under $\gamma$;
these points are regular and lie in the edge set of\/ $\Pi_i$. Near a fold point $p$ of
$\seg_i$ we use a clock chart adapted to $\Pi_i$ and the coordinates $(J,E)$ on the edge
sets $\{I=I_*(J,E)\}$ of Lemma~\ref{lem:edge}; the fold point continues by
Lemma~\ref{lem:edge-fold}. On the overlaps these local descriptions give the same arcs,
because all of them describe the edge set of\/ $\Pi_i$ near $\seg_i$; finitely many of them
cover the compact arc $\seg_i$. The end points of $\seg_i(E)$ are
defined as the points with the same frequency directions as the end points of $\seg_i$; for
the end points in $D_1$ and $D_2$ and for the old-wall nodes the same rule is used. All the
conditions of Definition~\ref{def:route}, the inclusions in $U$ and in $D_1,D_2$, the node
conditions and \ref{W2}--\ref{W4} are expressed by strict inequalities, or by the disjointness
of compact sets, and persist for $E$ close to $E_*$; \ref{W1} and the resonance modules of the
nodes depend only on the frequency directions. In (d), a point of the continued arcs
$\hat\seg(E)$ at which $\kappa$ is resonant and which is not on the continuation of
$C_\kappa$ lies on a continued arc with another row $\kappa'$, and its frequency direction is
the common point
of the lines of $\kappa$ and $\kappa'$, a rational point which does not depend on $E$. On an
ordinary segment the points with a given frequency direction continue uniquely. On a segment
through a fold point the frequency direction of the fold point is not rational at $E=E_*$, so
for $E$ close to $E_*$ the points of the segment with the given rational frequency direction
stay away from the fold point and continue uniquely as well, and no new ones appear.

The assertions (i)--(iii) of Theorem~\ref{thm:routes}(d) persist for the following reasons.
The vectors which are resonant at a continued node or at a continued point of $F_\kappa$ are
those which are resonant at the original point, because the frequency direction is the same.
Two of the arcs $\hat\seg$ which are disjoint stay disjoint for $E$ close to $E_*$. Two arcs
which meet at a free turn $x$ are, near $x$, preimages under $\gamma$ of two different lines,
so in the coordinates $(E,\gamma)$ near $x$ the continued arcs meet only at $x(E)$, and away
from $x$ they stay disjoint. For an old row $k$ the function $k\cdot g$ vanishes on the arcs
$\hat\seg$ only at the old-wall nodes on $W_k$, where the arc crosses the wall transversally
\textup{(}Lemma~\ref{lem:datum}(b)\textup{)}; by compactness, on the nearby levels it vanishes
on the continued arcs only near these nodes, that is, at the continued nodes. Finally, the
points of the arcs $\hat\seg$ which are not regular are the fold points of the segments, and
by Lemma~\ref{lem:edge-fold}(b) and compactness the points of the continued arcs which are not
regular are the continued fold points.
\end{proof}

Together with Lemma~\ref{lem:clock-change}, which compares two clock charts adapted to the same
edge, and with Proposition~\ref{prop:reference}\textup{(d)}, which provides a common
Diophantine condition for the finitely many fold points of the two routes on a set of
energies of density one at $E_*$, this completes the description of the unperturbed geometry
used in the sequel.

\part{Reduction to model systems}\label{part:reduction}

\section{The perturbed system on an energy level}\label{sec:level}

In this part we pass from the geometry of the integrable part to the perturbed systems. For
each kind of place on a route---a node, an old wall, a piece of an edge---we show that after
an explicit exact change of variables the system defined by $H+F$, restricted to an energy
level and written in the time of a clock, is close to a model Hamiltonian, and we estimate the
error. The errors are measured in the natural units of action of the place, and the estimates
keep track of the order in which the small parameters are chosen. The model systems themselves
are studied in Part~IV. Besides these normal forms, the part contains the general results on
invariant graphs near hyperbolic equilibria of some of the variables
\textup{(}Section~\ref{sec:nhim}\textup{)}, which are used to eliminate these variables.

Throughout the part $H\in\fH$ is fixed and $g=\nabla H$, $m=n-1$, $l=n-2$ as in Part~II.

\subsection{Conventions}\label{ss:conventions}
For a function $f$ on $\T^a\times\mathcal D$, where $\mathcal D\subset\R^b$ is the closure of a
bounded open set, $\|f\|_{C^k}$ denotes the maximum of the suprema of the derivatives of $f$ of
orders at most $k$. If $f$ depends also on a time variable, the norms are \emph{spatial}: the
derivatives are taken with respect to the other variables only, and the supremum is taken
over the time as well. No bounds for derivatives with respect to a fast time will ever be
needed.

A perturbation $F\in\cA_\sigma$ is real-analytic on $\T^n\times D$, and by
Lemma~\ref{lem:spaces}(c) for every $k$
\begin{equation}\label{eq:real-norms}
 \|F\|_{C^k(\T^n\times\overline D)}\le C_{k,\sigma}\,\|F\| ,
\end{equation}
where $\|F\|$ is the norm of\/ $\cA_\sigma$. The statements of this part are formulated for
perturbations of finite smoothness on real domains, because the perturbation will be
decomposed into pieces which are only smooth.

In a statement, a constant ``depending only on'' certain data may also depend on $H$, on the
chart and on the orders of smoothness involved.

\subsection{The level function of the perturbed system}\label{ss:level-function}
Let $p_*\in D$ with $g(p_*)\ne0$, let $E_*=H(p_*)$, and let $M$ be an integer clock chart
near $p_*$ (Definition~\ref{def:clock}), with rows $k_1,\dots,k_n$. As in
Section~\ref{ss:clock} we use the angles and the actions
\[
 (x,t)=M\theta\in\T^m\times\T,\qquad p=\sum_{i\le m}z_ik_i+Pk_n ,
\]
so that $x_i=k_i\cdot\theta$, the clock is $t=k_n\cdot\theta$, and
$p\cdot d\theta=z\cdot dx+P\,dt$. For a function $F$ on the phase space we write $F^M$ for
its expression in the variables $(x,t,z,P)$. Let $(z_*,P_*)$ be the coordinates of $p_*$, and
let $h(z,E)$ be the level function \eqref{eq:level}. We fix $\rho_0>0$ so small that $h$ is
analytic on a neighbourhood of
\[
 \Ball_*\times\cI_*,\qquad \Ball_*=\{|z-z_*|\le\rho_0\},\quad\cI_*=[E_*-\rho_0,E_*+\rho_0],
\]
that the set $\mathcal N_*$ of the points $p$ with coordinates $(z,P)$, $z\in\Ball_*$,
$|P+h(z,E)|\le\rho_0$ for some $E\in\cI_*$, is contained in $D$, and that the speed of the
clock satisfies $\nu=k_n\cdot g\ge2\nu_0>0$ on $\mathcal N_*$. We write $\nu^M(z,P)$ for the
speed of the clock as a function of the coordinates, so that $\nu^M=\partial_PH^M$, and
$\nu(z,E)=\nu^M(z,-h(z,E))$ for its value at the point of the level $E$ with the coordinate
$z$. The interval $\cI_*$ may be replaced by a smaller interval with the same centre; this
will be done when it is convenient, and it does not affect the statements of this section.

For a function $B$ on $\T^n\times\mathcal N_*$ we define its \emph{reduction to the level}
\begin{equation}\label{eq:reduction-op}
 (\mathsf r_EB)(x,t,z)=\frac{B^M\bigl(x,t,z,-h(z,E)\bigr)}{\nu(z,E)} .
\end{equation}

\begin{lemma}[level function]\label{lem:level-F}
Let $r\ge0$. There are $c_0>0$ and $C$, depending only on $r$, $\rho_0$, $\nu_0$, such that
for every real function $F\in C^{r+2}(\T^n\times\mathcal N_*)$ with $\|F\|_{C^{r+2}}\le c_0$
there is a unique function $h_F\in C^{r+2}(\T^m\times\T\times\Ball_*\times\cI_*)$ with
$|h_F-h|\le\rho_0/2$ and
\begin{equation}\label{eq:level-F}
 H^M\bigl(z,-h_F\bigr)+F^M\bigl(x,t,z,-h_F\bigr)=E,\qquad h_F=h_F(x,t,z,E).
\end{equation}
Moreover
\begin{equation}\label{eq:level-expansion}
 \bigl\|h_F-h-\mathsf r_EF\bigr\|_{C^r}\le C\,\|F\|_{C^{r+1}}^2,\qquad
 \|h_F-h_{F'}\|_{C^r}\le C\,\|F-F'\|_{C^{r+1}} ,
\end{equation}
where the norms on the left are taken in the variables $(x,t,z,E)$. If $F$ is analytic, so is
$h_F$.
\end{lemma}

\begin{proof}
The derivative of the left-hand side of \eqref{eq:level-F} with respect to $-h_F$ is
$\nu^M+\partial_PF^M\ge\nu_0$ if $c_0$ is small. Hence for $0\le\varsigma\le1$ the equation
with $\varsigma F$ in place of $F$ has a unique solution $h_\varsigma$ in the indicated
range, obtained from $h_0=h$ by continuation in $\varsigma$, and it is as smooth as the data.
Differentiating the equation in $\varsigma$ we get
\[
 \partial_\varsigma h_\varsigma
 =\frac{F^M(x,t,z,-h_\varsigma)}
 {\nu^M(z,-h_\varsigma)+\varsigma\,\partial_PF^M(x,t,z,-h_\varsigma)} .
\]
At $\varsigma=0$ the right-hand side is $\mathsf r_EF$. By implicit differentiation the derivatives of
$h_\varsigma$ of orders at most $r+1$ are bounded, the right-hand side is bounded in $C^{r+1}$
by $C\|F\|_{C^{r+1}}$, and its derivative in $\varsigma$ is bounded in $C^r$ by
$C\|F\|_{C^{r+1}}^2$. Here the denominator $D_\varsigma$ of the right-hand side contains
$\partial_PF^M$, and the hypothesis $\|F\|_{C^{r+2}}\le c_0$ is used: it bounds $1/D_\varsigma$
in $C^{r+1}$, and it bounds the term
$\varsigma\,F^M\,\partial_P^2F^M\,\partial_\varsigma h_\varsigma/D_\varsigma^2$ of the derivative in
$\varsigma$, whose norm in $C^r$ is at most
$C\|F\|_{C^{r+2}}\|F\|_{C^r}^2\le Cc_0\|F\|_{C^r}^2$; the other terms of this derivative are
bounded by $C\|F\|_{C^{r+1}}\|F\|_{C^r}$. Integration in $\varsigma$ gives the first estimate in
\eqref{eq:level-expansion}. The second one is obtained in the same way from the family
$F'+\varsigma(F-F')$.
\end{proof}

\begin{lemma}[reduction to the clock time]\label{lem:reduction}
In the situation of Lemma~\textup{\ref{lem:level-F}} let $E\in\cI_*$. On the part of the level
set $\{H+F=E\}$ which lies over $\mathcal N_*$ and on which $z\in\Ball_*$, $P=-h_F$, the
clock angle $t$ increases along the solutions of the system defined by $H+F$, with
$dt/d\mathsf t=\nu^M+\partial_PF^M\ge\nu_0$, where $\mathsf t$ is the time of this system.
Parametrized by $t$, the solutions satisfy
\begin{equation}\label{eq:reduced-system}
 \frac{dx}{dt}=\partial_zh_F(x,t,z,E),\qquad\frac{dz}{dt}=-\partial_xh_F(x,t,z,E).
\end{equation}
The restriction of the form $p\cdot d\theta$ to this part of the level set is
$z\cdot dx-h_F\,dt$.
\end{lemma}

\begin{proof}
In the symplectic coordinates $(x,t,z,P)$ the system is
$\dot x=\partial_z\mathsf H$, $\dot t=\partial_P\mathsf H$, $\dot z=-\partial_x\mathsf H$,
where $\mathsf H=H^M+F^M$. Differentiating the identity
$\mathsf H(x,t,z,-h_F)=E$ with respect to $z$ and $x$ we obtain
$\partial_z\mathsf H=\partial_P\mathsf H\,\partial_zh_F$ and
$\partial_x\mathsf H=\partial_P\mathsf H\,\partial_xh_F$. Dividing $\dot x$ and $\dot z$ by
$\dot t=\partial_P\mathsf H>0$ gives \eqref{eq:reduced-system}.
\end{proof}

Thus on a fixed energy level the dynamics is described by the non-autonomous Hamiltonian
system \eqref{eq:reduced-system} with $m$ degrees of freedom, Hamiltonian $h_F$ and time
$t\in\T$. We call it the \emph{reduced system} and $h_F$ the \emph{reduced Hamiltonian}. One
turn of the clock corresponds to one return of the solution to the section $\{t=0\}$ of the
level. The dependence on $E$ is only parametric, but it must be remembered that different
values of $E$ correspond to different invariant sets of one and the same system. The changes
of variables which lead from the reduced system to the normal forms of
Sections~\ref{sec:fullnode}--\ref{sec:freeturn} are shown in Figure~\ref{fig:normal-forms}.

\input{figures/fig-normal-forms}

\subsection{Units of action}\label{ss:units}
The following four elementary lemmas describe the changes of variables which will be used.
In each of them the old and the new systems are Hamiltonian, and we record the relation
between the action forms; the closed and exact terms are needed later, when actions of orbits
are compared in different charts. After the reduction to a level the action of the clock
does not appear any more, and from Section~\ref{sec:nhim} on the letter $P$ is used for other
momenta.

\begin{lemma}[rescaling]\label{lem:rescaling}
Let $\mathsf h(x,t,z)$ be a Hamiltonian on $\T^m\times\T\times\mathcal D$ with respect to the
form $dz\wedge dx$ and the time $t$. Let $z_0\in\R^m$, $c_0\in\R$ and $d,d'>0$, and put
\[
 z=z_0+d\,I,\qquad s=d'\,t,\qquad K(x,s,I)=\frac{\mathsf h(x,s/d',z_0+dI)-c_0}{d\,d'}.
\]
Then the system becomes the Hamiltonian system with Hamiltonian $K$, form $dI\wedge dx$ and
time $s$; the function $K$ has period $d'$ in $s$ \textup{(}more generally, period $d'T$ if\/
$\mathsf h$ is defined for $t\in\R$ and has period $T$ in $t$\textup{)}; and
\[
 \frac{z\cdot dx-\mathsf h\,dt}{d}=I\cdot dx-K\,ds+\frac{z_0\cdot dx}{d}-\frac{c_0\,ds}{d\,d'}.
\]
\end{lemma}

\begin{proof}
$dx/ds=d'^{-1}\partial_z\mathsf h=\partial_IK$ and
$dI/ds=(dd')^{-1}\,dz/dt=-(dd')^{-1}\partial_x\mathsf h=-\partial_xK$.
\end{proof}

Unless the contrary is said, the lemma is used with $d'=d$. The number $d$ is then the
\emph{unit of action} of the chart, the Hamiltonian is divided by $d^2$, and one turn of the
clock takes the time $d$. The last two terms of the formula are closed forms with constant
coefficients.

\begin{lemma}[shift of the actions]\label{lem:shift}
Let $K(x,s,I)$ be a Hamiltonian with respect to $dI\wedge dx$ and the time $s$, and let
$S(x,s)$ be a function of class $C^2$. The change of variables $I=J+\partial_xS(x,s)$
transforms the system into the Hamiltonian system with respect to $dJ\wedge dx$ with the
Hamiltonian
\[
 K'(x,s,J)=K\bigl(x,s,J+\partial_xS\bigr)+\partial_sS ,\qquad
 I\cdot dx-K\,ds=J\cdot dx-K'\,ds+dS .
\]
\end{lemma}

\begin{proof}
The identity of the forms is obvious, and it implies the statement. Directly:
$dx/ds=\partial_IK=\partial_JK'$ and
$dJ/ds=-\partial_xK-\partial_x^2S\,\partial_IK-\partial_s\partial_xS=-\partial_xK'$.
\end{proof}

\begin{lemma}[removal of non-resonant harmonics]\label{lem:homological}
Let $\mathsf h_0(z)$, $\mathsf f(x,t,z)$ and
\[
 G(x,t,z)=\sum_{(k,j)\in\mathsf S}G_{kj}(z)\,e^{2\pi i(k\cdot x+jt)}
\]
be real functions of class $C^{r+3}$ on $\T^m\times\T\times\mathcal D$, where
$\mathsf S\subset\Z^m\times\Z$ is finite and
\[
 |j+k\cdot\partial_z\mathsf h_0(z)|\ge c_1>0\qquad\text{for }(k,j)\in\mathsf S,\ z\in\mathcal D .
\]
Let
\begin{equation}\label{eq:homological}
 S=\sum_{(k,j)\in\mathsf S}\frac{G_{kj}(z)}{2\pi i\,(j+k\cdot\partial_z\mathsf h_0(z))}\,
 e^{2\pi i(k\cdot x+jt)},\qquad\text{so that}\quad
 \partial_tS+\partial_z\mathsf h_0\cdot\partial_xS=G .
\end{equation}
For $\lambda\in\R$ and $t\in\T$ let $\Phi^\lambda_t$ be the map of the flow of the
Hamiltonian $S(\cdot,t,\cdot)$ with respect to $dz\wedge dx$ at the time $\lambda$. Let
$\mathcal D'\subset\mathcal D$ be a compact set whose distance to the boundary of\/
$\mathcal D$ is positive. There are $\lambda_0>0$ and $C$, depending only on $r$, $c_1$,
$\mathsf S$, the distance from $\mathcal D'$ to the boundary and the norms of\/ $\mathsf h_0$
and $G$ in $C^{r+3}$, such that for $|\lambda|\le\lambda_0$ the maps $\Phi^\lambda_t$ are
defined on $\T^m\times\mathcal D'$, are exact symplectic, satisfy
$\|\Phi^\lambda_t-\id\|_{C^{r+1}}\le C|\lambda|$, and the change of variables
$(x,z)=\Phi^\lambda_t(x',z')$ transforms the system with the Hamiltonian
$\mathsf h_0+\lambda G+\mathsf f$ and the time $t$ into the Hamiltonian system with the
Hamiltonian
\[
 \mathsf h_0+\mathsf f+\varrho,\qquad
 \|\varrho\|_{C^r}\le C|\lambda|\bigl(|\lambda|+\|\mathsf f\|_{C^{r+1}}\bigr).
\]
Moreover, under this change of variables
\begin{equation}\label{eq:homological-form}
 z\cdot dx-(\mathsf h_0+\lambda G+\mathsf f)\,dt
 =z'\cdot dx'-(\mathsf h_0+\mathsf f+\varrho)\,dt+d\sigma_\lambda,\qquad
 \sigma_\lambda=\int_0^\lambda\bigl(z\cdot\partial_zS-S\bigr)\circ\Phi^\varsigma_t\,d\varsigma ,
\end{equation}
where $\sigma_\lambda$ is a function of $(x',t,z')$, periodic in $x'$ and $t$.
\end{lemma}

\begin{proof}
Consider the extended phase space with the additional pair $(t,P)$, the form
$dz\wedge dx+dP\wedge dt$ and the Hamiltonian $P+\mathsf h_0+\lambda G+\mathsf f$, whose
flow, taken with $t$ as the time, is the given system. The Hamiltonian $S$ does not depend
on $P$, so its flow $\widehat\Phi^\lambda$ on the extended space preserves $t$, acts on
$(x,z)$ by $\Phi^\lambda_t$, and adds to $P$ a function of $(x,t,z)$. Being symplectic, it
transforms the extended Hamiltonian into
$(P+\mathsf h_0+\lambda G+\mathsf f)\circ\widehat\Phi^\lambda$, which is again of the form
$P+{}$a function of $(x,t,z)$. For a function $f$ on the extended space
$\frac d{d\lambda}(f\circ\widehat\Phi^\lambda)=\{f,S\}\circ\widehat\Phi^\lambda$, where
$\{f,S\}=\partial_xf\cdot\partial_zS-\partial_zf\cdot\partial_xS-\partial_Pf\,\partial_tS$.
By \eqref{eq:homological}, $\{P+\mathsf h_0,S\}=-G$. Hence
\[
 (P+\mathsf h_0+\lambda G+\mathsf f)\circ\widehat\Phi^\lambda=P+\mathsf h_0+\mathsf f
 +\int_0^\lambda\bigl\{\lambda G+\mathsf f,S\bigr\}\circ\widehat\Phi^\varsigma\,d\varsigma
 -\int_0^\lambda(\lambda-\varsigma)\{G,S\}\circ\widehat\Phi^\varsigma\,d\varsigma ,
\]
and the two integrals are estimated in $C^r$ as stated. The estimate for $\Phi^\lambda_t$
follows from the equations of the flow. Finally, let $X$ be the vector field of the flow
$\widehat\Phi$. Then $\iota_X(dz\wedge dx+dP\wedge dt)=-dS$, so the Lie derivative of the
form $z\cdot dx+P\,dt$ along $X$ is $d(z\cdot\partial_zS-S)$, and
$(\widehat\Phi^\lambda)^*(z\cdot dx+P\,dt)=z\cdot dx+P\,dt+d\sigma_\lambda$. Since
$\widehat\Phi^\lambda$ maps the graph of minus the new Hamiltonian onto the graph of minus
the old one, the restriction of this identity to the graph is \eqref{eq:homological-form};
for a fixed $t$ it shows that $\Phi^\lambda_t$ is exact symplectic.
\end{proof}

The lemma will be applied to the harmonics of the old part of the perturbation which are not
resonant at a node. If $G$ has also a term which does not depend on the angles, this term is
included in $\mathsf f$ or in $\mathsf h_0$.

In the next lemma the divisor is frozen at one value of the frequency. This costs nothing in
the term which is removed, and it is the form of the averaging used on the edges, where the
term to be removed can be large.

\begin{lemma}[shift with a frozen denominator]\label{lem:frozen}
Let
\[
 K(Y,z,s,j,P)=\frac1d\,\varpi\cdot j+K_1(Y,z,s,j,P)+D(Y,z,s/d)
\]
be a Hamiltonian with respect to $dj\wedge dY+dP\wedge dz$ and the time $s$, where
$Y\in\T^{q}$, $j\in\R^q$, $z$ belongs to an open subset of\/ $\R^{q'}$ or of\/ $\T^{q'}$,
$q'\ge0$, $\varpi\in\R^q$, $d>0$, and
\[
 D(Y,z,t)=\sum_{(k,j')\in\mathsf S}D_{kj'}(z)\,e^{2\pi i(k\cdot Y+j't)},\qquad
 k\cdot\varpi+j'\ne0\quad\text{for }(k,j')\in\mathsf S ,
\]
with a finite set\/ $\mathsf S\subset\Z^q\times\Z$. Put
\begin{equation}\label{eq:frozen}
 S(Y,z,t)=-d\sum_{(k,j')\in\mathsf S}\frac{D_{kj'}(z)}{2\pi i\,(k\cdot\varpi+j')}\,
 e^{2\pi i(k\cdot Y+j't)} .
\end{equation}
Then the change of variables $j=j_1+\partial_YS$, $P=P_1+\partial_zS$, which does not change
the angles, transforms the system into the Hamiltonian system with the Hamiltonian
\[
 K'=\frac1d\,\varpi\cdot j_1+K_1\bigl(Y,z,s,j_1+\partial_YS,P_1+\partial_zS\bigr) ,
\]
and
\[
 j\cdot dY+P\cdot dz-K\,ds=j_1\cdot dY+P_1\cdot dz-K'\,ds+d\bigl(S(Y,z,s/d)\bigr).
\]
\end{lemma}

\begin{proof}
This is Lemma~\ref{lem:shift} for the function $S(Y,z,s/d)$ of the angles and the time: the
new Hamiltonian is $K$ at the shifted point plus
$\partial_s\bigl(S(Y,z,s/d)\bigr)=d^{-1}\partial_tS$, and by \eqref{eq:frozen}
$d^{-1}\partial_tS+d^{-1}\varpi\cdot\partial_YS=-D$.
\end{proof}

Thus the term $D$ is removed exactly, whatever its size, and the price is the change of $K_1$
under a shift of the momenta by the gradient of $S$, of size $d\,\|D\|_{C^1}$ divided by the
smallest divisor. Here $\varpi/d$ is the velocity of the free motion of the angles $Y$ in the
time $s$, so $\varpi$ is the vector of their frequencies in turns of the clock.

\subsection{Comparison of flows}\label{ss:comparison}
For reference we record the standard comparison of two flows on a bounded interval of time;
it is the estimate meant, without an explicit citation, where nearby systems are compared on
bounded intervals of time.

\begin{lemma}\label{lem:comparison}
Let $K(s,\cdot)$ and $K_0$ be Hamiltonians of class $C^{r+2}$, $r\ge0$, on a neighbourhood of
a compact set $\mathcal D_1$ in a symplectic manifold with fixed coordinates, where $K_0$ does
not depend on $s$ and $\sup_s\|K(s,\cdot)-K_0\|_{C^{r+1}}\le\xi$. Let $T>0$, and let
$\mathcal D_0\subset\mathcal D_1$ be a compact set such that the flow $\Phi^s_0$ of $K_0$ maps
$\mathcal D_0$ into the interior of\/ $\mathcal D_1$ for $|s|\le T$. There are $\xi_0>0$ and
$C$, depending only on $r$, $T$, $\|K_0\|_{C^{r+2}}$ and the distance from
$\Phi_0^{[-T,T]}(\mathcal D_0)$ to the boundary of\/ $\mathcal D_1$, such that for
$\xi\le\xi_0$ the solutions of the system of $K$ with initial points in $\mathcal D_0$ at any
initial time $s_0$ stay in $\mathcal D_1$ for $|s-s_0|\le T$, and the corresponding maps
$\Phi^{s_0,s}$ satisfy
\[
 \|\Phi^{s_0,s}-\Phi_0^{s-s_0}\|_{C^r(\mathcal D_0)}\le C\,\xi\,|s-s_0| .
\]
In particular, if $K$ has period $d\le T$ in $s$, the return map $f=\Phi^{0,d}$ satisfies
$\|f-\Phi^d_0\|_{C^r}\le C\,d\,\xi$ and $\|f-\id-d\,X_{K_0}\|_{C^r}\le C\,d\,(\xi+d)$, where
$X_{K_0}$ is the Hamiltonian vector field of $K_0$.
\end{lemma}

\begin{proof}
The vector fields differ by at most $C\xi$ in $C^r$. The estimate for the solutions follows
from Gronwall's inequality as long as they stay in $\mathcal D_1$, and it shows that they do
not leave $\mathcal D_1$ before the time $T$. The estimates for the derivatives with respect
to the initial point follow in the same way from the equations in variations, by induction on
the order. The last assertion follows from $\Phi^d_0=\id+d\,X_{K_0}+O(d^2)$ in $C^r$.
\end{proof}

\section{Elimination of hyperbolic pairs}\label{sec:nhim}

Near a node or an edge of a route the normal forms of
Sections~\ref{sec:fullnode}--\ref{sec:freeturn} contain pairs of conjugate variables which are close to a hyperbolic equilibrium, while the
remaining pairs move along an almost integrable motion, possibly with a very large speed. In
this section we prove that such pairs can be eliminated: all the solutions which stay near the
equilibrium lie on an invariant graph over the remaining variables, the restricted system is
again Hamiltonian, and its Hamiltonian is computed up to an error of the second order in the
size of the perturbation. Results of this type go back to
\cite{Fenichel71,HPS77}. We need them with constants which do not depend on the speed of the
free motion nor on the period of the time dependence, and with a control of the Hamiltonian
which is not standard; therefore complete proofs are given. The smoothness of the graphs is
obtained by the method of scales of weighted spaces \cite{VvG87}.

\subsection{Invariant graphs}\label{ss:graphs}
Let $\mathsf E_c$, $\mathsf E_-$, $\mathsf E_+$ be finite-dimensional real normed spaces and
$\mathsf E=\mathsf E_c\times\mathsf E_-\times\mathsf E_+$ with the norm
$|u|=\max(|c|,|y_-|,|y_+|)$ for $u=(c,y_-,y_+)$. We write $y=(y_-,y_+)$. Consider the system
\begin{equation}\label{eq:nh-system}
 \dot c=R_c(t,u),\qquad \dot y_-=L_-y_-+R_-(t,u),\qquad \dot y_+=L_+y_++R_+(t,u),
\end{equation}
where $L_\pm$ are linear operators on $\mathsf E_\pm$ and
$R=(R_c,R_-,R_+):\R\times\mathsf E\to\mathsf E$. Let $k\ge1$ be an integer and let $M\ge1$,
$\mu>0$, $\epsilon\ge0$, $\varrho\ge0$, $C_2,\dots,C_{k+2}$ be numbers. We assume:
\begin{enumerate}[label=\textup{(N\arabic*)},leftmargin=*]
\item\label{N1} $\|e^{tL_-}\|\le Me^{-\mu t}$ and $\|e^{-tL_+}\|\le Me^{-\mu t}$ for $t\ge0$.
\item\label{N2} $R$ is continuous, of class $C^{k+2}$ in $u$ for every $t$, and its derivatives
in $u$ of orders at most $k+2$ are continuous in $(t,u)$. Moreover
\[
 \|D_uR(t,u)\|\le\epsilon,\qquad\|D^j_uR(t,u)\|\le C_j\quad(2\le j\le k+2)
\]
for all $(t,u)$, and $\sup_t|R(t,0)|<\infty$.
\item\label{N3} $|R_\pm(t,c,0)|\le\varrho$ for all $(t,c)$.
\end{enumerate}
The function $R_c$ need not be bounded. We put
\begin{equation}\label{eq:nh-alpha}
 \mu_0=\frac{\mu}{4(k+3)},\qquad\epsilon_0=\frac{\mu}{16(k+3)M} .
\end{equation}

\begin{theorem}[invariant graph]\label{thm:graph}
Assume \ref{N1}--\ref{N3} and $\epsilon\le\epsilon_0$. Then:
\begin{enumerate}[label=\textup{(\alph*)},leftmargin=*]
\item For every $(t_0,c_0)\in\R\times\mathsf E_c$ there is exactly one solution
$u(t)=(c(t),y(t))$, $t\in\R$, of \eqref{eq:nh-system} with $c(t_0)=c_0$ and
$\sup_te^{-\mu_0|t-t_0|}|y(t)|<\infty$. We put $Z(t_0,c_0)=y(t_0)$.
\item $|Z(t,c)|\le2M\varrho/\mu$. The set $\mathcal G=\{(t,c,Z(t,c))\}$ is invariant under
\eqref{eq:nh-system}, and it contains every solution $u(t)$, $t\in\R$, of
\eqref{eq:nh-system} for which $\sup_t|y(t)|<\infty$.
\item $Z$ is continuous, of class $C^k$ in $c$, its derivatives in $c$ are continuous in
$(t,c)$, and
\[
 \|D_cZ\|\le\frac{2M\epsilon}{\mu},\qquad\|D_c^jZ\|\le C'_j\quad(2\le j\le k),
\]
where $C'_j$ depends only on $k$, $M$, $\mu$ and $C_2,\dots,C_{j}$.
\item If $R$ is periodic in $t$, or invariant under a translation of\/ $\mathsf E_c$, then $Z$
has the same property.
\end{enumerate}
\end{theorem}

\begin{proof}
For $\rho>0$ and $t_0\in\R$ let $\mathfrak X_\rho$ be the Banach space of the continuous
functions $u:\R\to\mathsf E$ with $\|u\|_\rho=\sup_te^{-\rho|t-t_0|}|u(t)|<\infty$. Let
$\mathcal K$ be the linear operator which maps a function $\phi=(\phi_c,\phi_-,\phi_+)$ to
\[
 (\mathcal K\phi)(t)=\Bigl(\int_{t_0}^t\phi_c(\tau)\,d\tau,\
 \int_{-\infty}^te^{(t-\tau)L_-}\phi_-(\tau)\,d\tau,\
 -\int_t^{\infty}e^{(t-\tau)L_+}\phi_+(\tau)\,d\tau\Bigr).
\]
Using $e^{\rho|\tau-t_0|}\le e^{\rho|t-t_0|}e^{\rho|t-\tau|}$ and \ref{N1} we see that for
$0<\rho<\mu$ the operator $\mathcal K$ is bounded on $\mathfrak X_\rho$, with
\begin{equation}\label{eq:K-norm}
 \|\mathcal K\|_{\mathfrak X_\rho\to\mathfrak X_\rho}\le\max\Bigl(\frac1\rho,\frac{M}{\mu-\rho}\Bigr)
 \le\frac{1}{4\epsilon_0}\qquad\text{for }\mu_0\le\rho\le(k+3)\mu_0 .
\end{equation}

\emph{Existence and uniqueness.} A function $u\in\mathfrak X_{\mu_0}$ is a solution of
\eqref{eq:nh-system} with $c(t_0)=c_0$ if and only if
\begin{equation}\label{eq:LP}
 u=(c_0,0,0)+\mathcal K\bigl[R(\cdot,u(\cdot))\bigr] .
\end{equation}
Indeed, \eqref{eq:LP} implies \eqref{eq:nh-system} by differentiation; conversely, for a
solution in $\mathfrak X_{\mu_0}$ the formula of variation of constants on $[\tau,t]$ gives the
second component of \eqref{eq:LP} in the limit $\tau\to-\infty$, because
$|e^{(t-\tau)L_-}y_-(\tau)|\le Me^{-\mu(t-\tau)}\|u\|_{\mu_0} e^{\mu_0|\tau-t_0|}\to0$, and
similarly for the third component. By \ref{N2},
$|R(\tau,u)-R(\tau,u')|\le\epsilon|u-u'|$ and $|R(\tau,u(\tau))|\le C+\epsilon|u(\tau)|$, so
by \eqref{eq:K-norm} the right-hand side of \eqref{eq:LP} is a contraction of\/
$\mathfrak X_\rho$ with constant $\frac14$ for every $\rho\in[\mu_0,(k+3)\mu_0]$. Its fixed
point $u=u(\cdot\,;t_0,c_0)$ is the same for all these $\rho$. A solution of
\eqref{eq:nh-system} with $c(t_0)=c_0$ and $\sup_te^{-\mu_0|t-t_0|}|y(t)|<\infty$ belongs to
$\mathfrak X_{\mu_0}$: by \ref{N2} and Gronwall's inequality $|c(t)|$ grows at most like
$e^{\mu_0|t-t_0|}$, since $\epsilon<\mu_0$. This proves (a).

\emph{Bound and invariance.} The closed subset of\/ $\mathfrak X_{\mu_0}$ defined by
$\sup_t|y(t)|\le2M\varrho/\mu$ is mapped into itself by the right-hand side of \eqref{eq:LP}:
by \ref{N3}, $|R_\pm(\tau,u)|\le\varrho+\epsilon|y|$, and
$(M/\mu)(\varrho+2M\epsilon\varrho/\mu)\le2M\varrho/\mu$. Hence the fixed point lies in it. If
$u=u(\cdot\,;t_0,c_0)$ and $t_1\in\R$, then $u$ is a solution with bounded $y$, so by (a),
applied at the time $t_1$ with the initial value $c(t_1)$, we have $y(t_1)=Z(t_1,c(t_1))$.
For the same reason every solution with bounded $y$ lies on $\mathcal G$. This proves (b),
and (d) follows from the uniqueness.

\emph{Lipschitz estimate.} Let $u=u(\cdot\,;t_0,c_0)$ and $u'=u(\cdot\,;t_0,c_0')$. Subtracting
the equations \eqref{eq:LP} we get $\|u-u'\|_{\mu_0}\le|c_0-c_0'|+\frac14\|u-u'\|_{\mu_0}$, so
$\|u-u'\|_{\mu_0}\le\frac43|c_0-c_0'|$. The components $y_\pm$ of $u-u'$ at $t=t_0$ are
bounded by $M\epsilon(\mu-\mu_0)^{-1}\|u-u'\|_{\mu_0}\le2M\epsilon\mu^{-1}|c_0-c_0'|$. Thus
$Z$ is Lipschitz in $c$ with the constant $2M\epsilon/\mu$, uniformly in $t$. To see that it
is continuous in $t$, let $u_1=(c_1(\cdot),y_1(\cdot))$ be the solution $u(\cdot\,;t_1,c_1)$.
By the invariance $Z(t_0,c_1(t_0))=y_1(t_0)$ for every $t_0$, hence
\[
 |Z(t_0,c_1)-Z(t_1,c_1)|\le|y_1(t_0)-y_1(t_1)|+\frac{2M\epsilon}{\mu}\,|c_1(t_0)-c_1(t_1)| ,
\]
which tends to zero as $t_0\to t_1$.

\emph{Smoothness.} For $1\le j\le k$ we define functions $u^{(j)}$ on $\R$ with values in the
symmetric $j$-linear maps $\mathsf E_c^j\to\mathsf E$ as the solutions of the linear equations
\begin{equation}\label{eq:LP-j}
 u^{(j)}=\mathbf 1_j+\mathcal K\bigl[D_uR(\cdot,u)\,u^{(j)}+S_j\bigr],
\end{equation}
where $\mathbf 1_1=(\id_{\mathsf E_c},0,0)$, $\mathbf 1_j=0$ for $j\ge2$, $S_1=0$, and for
$j\ge2$ the function $S_j$ is the sum of the terms
$D_u^iR(\cdot,u)[u^{(j_1)},\dots,u^{(j_i)}]$ with $i\ge2$, $j_1+\dots+j_i=j$, which appear in
the formula for the $j$-th derivative of a composition. By induction,
$u^{(j)}\in\mathfrak X_{j\mu_0}$ with a norm bounded in terms of $k,M,\mu,C_2,\dots,C_j$:
the weights of the factors of each term of $S_j$ add up to $j\mu_0$, and the linear operator
$\mathcal K[D_uR(\cdot,u)\,\cdot\,]$ has norm at most $\frac14$ in
$\mathfrak X_{j\mu_0}$ by \eqref{eq:K-norm}.

We claim that $u^{(j)}$ is the derivative of $u^{(j-1)}$ with respect to $c_0$, where
$u^{(0)}=u$. Let $j=1$. For $h\in\mathsf E_c$ let $u_h=u(\cdot\,;t_0,c_0+h)$ and
$w_h=u_h-u-u^{(1)}h$. Then
\[
 w_h=\mathcal K\bigl[D_uR(\cdot,u)\,w_h+r_h\bigr],\qquad
 r_h=R(\cdot,u_h)-R(\cdot,u)-D_uR(\cdot,u)(u_h-u),
\]
and $|r_h(\tau)|\le\frac12C_2|u_h(\tau)-u(\tau)|^2\le C_2|h|^2e^{2\mu_0|\tau-t_0|}$ by the
Lipschitz estimate. Hence $\|r_h\|_{2\mu_0}\le C_2|h|^2$, and since
$\mathcal K[D_uR(\cdot,u)\,\cdot\,]$ is a contraction of\/ $\mathfrak X_{2\mu_0}$, we obtain
$\|w_h\|_{2\mu_0}\le C|h|^2$. In particular $|w_h(t)|\le C|h|^2e^{2\mu_0|t-t_0|}$ for every
$t$, so $u$ is differentiable in $c_0$ with derivative $u^{(1)}$, and $u_h-u=O(|h|)$ in
$\mathfrak X_{\mu_0}$. For $j\ge2$ the argument is the same: the difference
$u^{(j-1)}(\cdot\,;c_0+h)-u^{(j-1)}(\cdot\,;c_0)-u^{(j)}h$ satisfies a linear equation of the
form \eqref{eq:LP-j} whose inhomogeneous term is a sum of products in which one factor is a
remainder of the Taylor formula of order one of a function $D^i_uR(\cdot,u)$, $i\le j$, or of
a function $u^{(j')}$, $j'<j$; by the bounds for $D^{i+2}_uR$ and by the induction hypothesis
this term is $O(|h|^2)$ in $\mathfrak X_{(j+1)\mu_0}$, and $(j+1)\mu_0\le(k+3)\mu_0$. Thus
$u$ is $k$ times differentiable in $c_0$, with $D^j_{c_0}u=u^{(j)}$, and the same estimates
show that $u^{(j)}(t)$ depends continuously on $(t_0,c_0)$. Since $Z(t_0,c_0)$ is the
component $y$ of $u(t_0;t_0,c_0)$, this proves (c).
\end{proof}

\begin{remark}\label{rem:graph-parameters}
\begin{enumerate}[label=\textup{(\arabic*)},leftmargin=*]
\item The function $R_c$ enters the hypotheses only through its derivatives: no bound for
$R_c$ itself appears in the constants. Thus a large velocity of the central variables does
no harm if it depends weakly on $u$. Moreover, a linear term in $R_c$ which is nilpotent,
like the twist $\dot Y=\Omega'J$ of a pair of central variables $(Y,J)$, is made small by a
change of the norm of\/ $\mathsf E_c$. These are the reasons why the constants of
Theorem~\ref{thm:hyp} below do not depend on the speed of the free motion.
\item Parameters are included in $c$ as additional components with zero velocity. Thus, if
$R$ depends on a parameter $e$ in such a way that \ref{N2} holds for the derivatives with
respect to $(u,e)$, then $Z$ is of class $C^k$ in $(c,e)$ with the same bounds.
\end{enumerate}
\end{remark}

\subsection{Strong stable and unstable fibres}\label{ss:fibres}
The solutions which approach the invariant graph in the future do so along fibres attached
to its points.

\begin{theorem}[fibres]\label{thm:fibres}
Assume \ref{N1}--\ref{N3} and $\epsilon\le\epsilon_0$, and put $\mu_1=\mu/2$. Let $t_0\in\R$
and let
\[
 V(t)=\bigl(c(t),Z(t,c(t))\bigr)
\]
be a solution lying on the graph $\mathcal G$.
\begin{enumerate}[label=\textup{(\alph*)},leftmargin=*]
\item For every $\xi\in\mathsf E_-$ there is exactly one solution $u(t)$, $t\ge t_0$, of
\eqref{eq:nh-system} such that the $\mathsf E_-$-component of $u(t_0)-V(t_0)$ is $\xi$ and
$\sup_{t\ge t_0}e^{\mu_1(t-t_0)}|u(t)-V(t)|<\infty$. It satisfies
\[
 |u(t)-V(t)|\le2M|\xi|\,e^{-\mu_1(t-t_0)}\qquad(t\ge t_0).
\]
We put $\mathsf W^s(t_0,c_0;\xi)=u(t_0)$, where $c_0=c(t_0)$.
\item The map $(c_0,\xi)\mapsto\mathsf W^s(t_0,c_0;\xi)$ is of class $C^k$. Its derivatives
with respect to $\xi$ alone are bounded in terms of $k,M,\mu,C_2,\dots,C_{k+2}$, and for every
$\bar\xi>0$ all its derivatives of orders at most $k$ are bounded on the set
$\{|\xi|\le\bar\xi\}$ in terms of these numbers and $\bar\xi$. The components
$\mathsf E_c\times\mathsf E_+$ of\/ $\mathsf W^s(t_0,c_0;\xi)-(c_0,Z(t_0,c_0))$ are bounded by
$\frac{4M\epsilon}{\mu}\cdot2M|\xi|$, and their derivatives in $\xi$ by
$\frac{8M^2\epsilon}{\mu}$. For the solutions $u$ of \textup{(a)} with $|\xi|\le\bar\xi$, the
derivatives of $u(t)-V(t)$ of order $j\le k$ with respect to $(c_0,\xi)$ are bounded by
$C\,e^{-(\mu_1-j\mu_0)(t-t_0)}$, where $C$ depends also on $\bar\xi$, while those of\/ $V(t)$
are bounded by $C\,e^{j\mu_0(t-t_0)}$.
\item If a solution $u(t)$, $t\ge t_0$, of \eqref{eq:nh-system} satisfies
$\sup_{t\ge t_0}e^{\mu'(t-t_0)}|u(t)-V(t)|<\infty$ for some $\mu'\ge\mu/4$, then
$u(t_0)=\mathsf W^s(t_0,c_0;\xi)$ for some $\xi$. If\/ $V'$ is another solution lying on
$\mathcal G$ and $|u(t)-V'(t)|\to0$ faster than $e^{-\mu t/8}$, then $V'=V$.
\item The function $Z$ is of class $C^1$ in $(t,c)$, and the map
$(t_0,c_0,\xi)\mapsto\mathsf W^s(t_0,c_0;\xi)$ is of class $C^1$.
\end{enumerate}
The same statements hold for $t\le t_0$ with the roles of\/ $\mathsf E_-$ and $\mathsf E_+$
exchanged; the corresponding map is denoted by $\mathsf W^u$.
\end{theorem}

The set of the points $\mathsf W^s(t_0,c_0;\xi)$, $\xi\in\mathsf E_-$, is the \emph{strong
stable fibre} of the point $(c_0,Z(t_0,c_0))$ at the time $t_0$, and this point is the
\emph{base} of the fibre. By (c) the base is determined by any point of the fibre.

\begin{proof}
(a) For $\rho>0$ let $\mathfrak Y_\rho$ be the space of the continuous functions
$\eta:[t_0,\infty)\to\mathsf E$ with
$\|\eta\|^+_\rho=\sup_{t\ge t_0}e^{\rho(t-t_0)}|\eta(t)|<\infty$. The function $\eta=u-V$
satisfies the equations \eqref{eq:nh-system} with $R$ replaced by
$\Theta(t)=R(t,V+\eta)-R(t,V)$, and $|\Theta|\le\epsilon|\eta|$. As in the proof of
Theorem~\ref{thm:graph}, a function $\eta\in\mathfrak Y_\rho$ with $\eta_-(t_0)=\xi$ is a
solution if and only if
\begin{gather*}
 \eta_-(t)=e^{(t-t_0)L_-}\xi+\int_{t_0}^te^{(t-\tau)L_-}\Theta_-(\tau)\,d\tau,\\
 \eta_+(t)=-\int_t^\infty e^{(t-\tau)L_+}\Theta_+(\tau)\,d\tau,\qquad
 \eta_c(t)=-\int_t^\infty\Theta_c(\tau)\,d\tau .
\end{gather*}
For $\mu/4\le\rho\le3\mu/4$ the integral operators have norms at most
$\max(M/(\mu-\rho),M/(\mu+\rho),1/\rho)\le4M/\mu$ in $\mathfrak Y_\rho$, and
$4M\epsilon/\mu\le\frac14$. Hence the right-hand side is a contraction, the fixed point is
the same for all these $\rho$, and $\|\eta\|^+_\rho\le M|\xi|+\frac14\|\eta\|^+_\rho$.

(b) The bounds for the components in $\mathsf E_c\times\mathsf E_+$ follow from the last two
integral equations at $t=t_0$ and from the same equations for the derivative in $\xi$. The
smoothness is proved as in Theorem~\ref{thm:graph}: the formal derivatives of order $j$ of
$V$ with respect to $c_0$ belong to the spaces of growth $e^{j\mu_0(t-t_0)}$, those of
$\eta$ are sought in $\mathfrak Y_{\mu_1-j\mu_0}$, and $\mu_1-(k+2)\mu_0\ge\mu/4$. Every
term in the equation for a derivative of $\eta$ contains either a derivative of $\eta$ of
lower order or a difference of the values of a derivative of $R$ at $V+\eta$ and at $V$,
which is bounded by $C|\eta|$; in both cases the weights add up to at least
$\mu_1-j\mu_0$. The difference quotients are treated as before, with the loss of one more
weight $\mu_0$. By (a), $|\eta(t)|\le2M|\xi|\,e^{-\mu_1(t-t_0)}$, so the bounds obtained in
this way are polynomials in $|\xi|$, which gives the bounds on the sets
$\{|\xi|\le\bar\xi\}$. They cannot be made uniform in $\xi$ when a derivative with respect
to $c_0$ is involved: the equation for $\partial_{c_0}\eta$ contains the term
$(D_uR(t,V+\eta)-D_uR(t,V))\,\partial_{c_0}V$, which is small only through the factor
$|\eta|$. The derivatives with respect to $\xi$ alone are bounded uniformly, because $V$ does
not depend on $\xi$: the inhomogeneous part of the equation for such a derivative of order
$j$ is $e^{(t-t_0)L_-}$ (in the component $\mathsf E_-$) for $j=1$, and for $j\ge2$ a sum of terms
$D_u^iR(t,V+\eta)[\partial_\xi^{j_1}\eta,\dots,\partial_\xi^{j_i}\eta]$ with $i\ge2$ and
$j_1+\dots+j_i=j$, whose norms in $\mathfrak Y_{\mu_1}$ are bounded by induction in terms of
$k,M,\mu,C_2,\dots,C_{k+2}$.

(c) If $\eta=u-V\in\mathfrak Y_{\mu'}$ with $\mu/4\le\mu'\le3\mu/4$, then $\eta$
satisfies the three integral equations with $\xi=\eta_-(t_0)$, so it is the fixed point of
(a); if $\mu'>3\mu/4$, then also $\eta\in\mathfrak Y_{3\mu/4}$. For two solutions $V,V'$ on
$\mathcal G$ the central components satisfy $\dot c=R_c(t,c,Z(t,c))$, a system whose
right-hand side has Lipschitz constant at most $2\epsilon$; hence
$|c(t)-c'(t)|\ge e^{-2\epsilon(t-t_0)}|c(t_0)-c'(t_0)|$, and $2\epsilon<\mu/8$. Thus $V$ and
$V'$ cannot approach each other faster than $e^{-\mu t/8}$ unless they coincide.

(d) By Theorem~\ref{thm:graph}(c) the derivative $D_cZ$ is continuous in $(t,c)$. Let
$u(t)=(c(t),y(t))$ be the solution on the graph with $c(t_0)=c_0$. Then $Z(t,c(t))=y(t)$,
and
\[
 Z(t,c_0)-Z(t_0,c_0)=y(t)-y(t_0)
 -\int_0^1D_cZ\bigl(t,c_0+\theta\,(c(t)-c_0)\bigr)\,d\theta\cdot\bigl(c(t)-c_0\bigr).
\]
Dividing by $t-t_0$ we see that $\partial_tZ(t_0,c_0)$ exists and equals
$\dot y(t_0)-D_cZ(t_0,c_0)\,\dot c(t_0)$, which is a continuous function of $(t_0,c_0)$.
Hence $Z$ is of class $C^1$, and the solutions on the graph depend in a $C^1$ way on the
time and on the initial point. Let $\Phi^{t_1,t_0}$ be the map of the solutions of
\eqref{eq:nh-system} from the time $t_0$ to the time $t_1$; by \ref{N2} it is of class
$C^1$ in $(t_1,u)$. Fix $t_0$, and let $u$ be the solution of (a) for $(c_0,\xi)$. For
every $t_1\in\R$ the solution $u(t)$, $t\ge t_1$, satisfies the condition of (a) at the
initial time $t_1$, so by the uniqueness
\[
 \Phi^{t_1,t_0}\bigl(\mathsf W^s(t_0,c_0;\xi)\bigr)=\mathsf W^s(t_1,c_1;\xi'),\qquad
 c_1=c(t_1),\quad\xi'=g(t_1,c_0,\xi),
\]
where $g$ is the $\mathsf E_-$-component of $u(t_1)-V(t_1)$. By (b) and by what has been
said, $g$ is of class $C^1$, and $g(t_0,c_0,\xi)=\xi$; the map $(t_1,c_0)\mapsto c_1$ is
of class $C^1$ together with its inverse $c_0=c_0(t_1,c_1)$ for fixed $t_1$. By the
implicit function theorem, near any given point $(t_0,c_0^*,\xi^*)$ the equation
$g(t_1,c_0(t_1,c_1),\xi)=\xi'$ has a solution $\xi=\xi(t_1,c_1,\xi')$ of class $C^1$, and
$\mathsf W^s(t_1,c_1;\xi')=\Phi^{t_1,t_0}\bigl(\mathsf W^s(t_0,c_0(t_1,c_1);\xi)\bigr)$ is
of class $C^1$ near this point. Since $t_0$ is arbitrary, this proves (d).
\end{proof}

\subsection{Hamiltonian systems}\label{ss:hyp}
Let $q,q'\ge1$ be integers. We consider Hamiltonians which depend on the time $s\in\R$, on $q$
pairs of conjugate variables $w=(Y,J)\in\R^q\times\R^q$ which will be kept, and on $q'$ pairs
$\zeta=(x,P)\in\R^{q'}\times\R^{q'}$ which will be eliminated. The symplectic form is
$dJ\wedge dY+dP\wedge dx$, so that
$\dot Y=\partial_J\mathcal H$, $\dot J=-\partial_Y\mathcal H$,
$\dot x=\partial_P\mathcal H$, $\dot P=-\partial_x\mathcal H$; we write
$\dot\zeta=\mathbb J\,\partial_\zeta\mathcal H$. Let
\begin{equation}\label{eq:hyp-H}
 \mathcal H(s,w,\zeta)=\mathsf h(J)+N(\zeta,J)+G(s,w,\zeta),\qquad|\zeta|<3\rho_1 ;
\end{equation}
here and in Theorem~\ref{thm:hyp} below $|\zeta|$ is the Euclidean norm of $\zeta\in\R^{2q'}$.
Let $r\ge1$ be an integer, let $C_0\ge1$, $\rho_1>0$, and let $L_0=\mathbb JA_0$, with a
symmetric matrix $A_0$, be a hyperbolic linear operator on $\R^{2q'}$, that is, an operator
without eigenvalues on the imaginary axis. Being the operator of a linear Hamiltonian system,
$L_0$ has stable and unstable subspaces of dimension $q'$. We assume:
\begin{enumerate}[label=\textup{(P\arabic*)},leftmargin=*]
\item\label{P1} $\mathsf h\in C^{r+6}(\R^q)$ and $|D^i\mathsf h|\le C_0$ for $2\le i\le r+6$.
\item\label{P2} $N$ is of class $C^{r+6}$ with derivatives of orders at most $r+6$ bounded by
$C_0$; $N(0,J)=0$ and $\partial_\zeta N(0,J)=0$ for all $J$; and
\[
 \bigl\|\mathbb J\,\partial^2_\zeta N(0,J)-L_0\bigr\|\le\epsilon_1\qquad\text{for all }J.
\]
\item\label{P3} $G$ is continuous, of class $C^{r+6}$ in $(w,\zeta)$ with derivatives
continuous in all the variables, and $\sup_s\|G(s,\cdot)\|_{C^{r+6}}\le\epsilon_2$.
\end{enumerate}
No bound is assumed for $\mathsf h$ and for its first derivative, which is the velocity of
the free motion of the angles $Y$.

\begin{theorem}[elimination of hyperbolic pairs]\label{thm:hyp}
There are positive numbers $\rho\le\rho_1$, $\epsilon_1^0$, $\epsilon_2^0$ and $C$, depending only on
$q,q',r,C_0,\rho_1$ and $L_0$, where $\epsilon_1^0$ depends only on $q'$, $r$ and $L_0$, such that if \ref{P1}--\ref{P3} hold with
$\epsilon_1\le\epsilon_1^0$ and $\epsilon_2\le\epsilon_2^0$, then:
\begin{enumerate}[label=\textup{(\alph*)},leftmargin=*]
\item \emph{Graph of full stay.} There is a continuous function
$\zeta=\mathsf Z(s,w)$ with $|\mathsf Z|\le\rho/2$ whose graph is invariant under the system
of\/ $\mathcal H$ and contains every solution $(w(s),\zeta(s))$, $s\in\R$, such that
$|\zeta(s)|\le\rho$ for all $s$. The function $\mathsf Z$ is continuously differentiable,
of class $C^{r+2}$ in $w$, and
\begin{equation}\label{eq:hyp-Z}
 \sup_s\|\mathsf Z(s,\cdot)\|_{C^{r+2}}\le C\epsilon_2,\qquad
 \sup_s\bigl\|\bigl(\partial_s+\mathsf h'(J)\cdot\partial_Y\bigr)\mathsf Z(s,\cdot)\bigr\|_{C^{r+1}}\le C\epsilon_2 .
\end{equation}
If\/ $\mathcal H$ is periodic in $s$ or in some of the variables $Y$, so is $\mathsf Z$.
\item \emph{Restricted system.} There are diffeomorphisms $\Psi_s$ of\/ $\R^{2q}$,
of class $C^1$ in $(s,\hat w)$, with $\sup_s\|\Psi_s-\id\|_{C^{r+1}}\le C\epsilon_2^2$, such that in
the coordinates $\hat w=(\hat Y,\hat J)=\Psi_s^{-1}(w)$ on the graph the restricted system
is the Hamiltonian system with respect to $d\hat J\wedge d\hat Y$ with the Hamiltonian
\begin{equation}\label{eq:hyp-restricted}
 \widehat{\mathcal H}(s,\hat w)=\mathsf h(\hat J)+G(s,\hat w,0)+G_2(s,\hat w),\qquad
 \sup_s\|G_2(s,\cdot)\|_{C^{r+1}}\le C\epsilon_2^2 ;
\end{equation}
the function $\widehat{\mathcal H}$ is continuous, of class $C^{r+1}$ in $\hat w$, and its
derivatives with respect to $\hat w$ are continuous in $(s,\hat w)$.
Moreover, if\/ $\imath(s,\hat w)=(s,\Psi_s(\hat w),\mathsf Z(s,\Psi_s(\hat w)))$ is the
corresponding parametrization of the graph, then
\begin{equation}\label{eq:hyp-form}
 \imath^*\bigl(J\cdot dY+P\cdot dx-\mathcal H\,ds\bigr)
 =\hat J\cdot d\hat Y-\widehat{\mathcal H}\,ds+d\mathfrak G
\end{equation}
for a function $\mathfrak G(s,\hat w)$ of class $C^1$. If\/ $\mathcal H$ is periodic in $s$ or
in some of the variables $Y$, then $\Psi_s-\id$, $G_2$ and $\mathfrak G$ are periodic in $s$,
respectively in the corresponding variables $\hat Y$, with the same periods.
\end{enumerate}
\end{theorem}

The essential points are that the constants depend neither on $\mathsf h'$ nor on the period
of $G$ in $s$, and that the error $G_2$ is of the second order: the Hamiltonian of the
restricted system is obtained, up to $O(\epsilon_2^2)$, by putting $\zeta=0$. The change of
coordinates $\Psi_s$ is called the \emph{canonization} of the graph. The graph, its fibres
and the radii of the theorem are shown in Figure~\ref{fig:graph-fibres}.

\input{figures/fig-graph-fibres}

\begin{proof}
\emph{Step 1: the vector field.} Let $N_2(J)=\partial^2_\zeta N(0,J)$ and
$\partial_\zeta N=N_2(J)\zeta+N_3(\zeta,J)$. The system is
\[
 \dot w=\mathsf V(J)+F(s,w,\zeta),\qquad\dot\zeta=L_0\zeta+B(s,w,\zeta),
\]
where $\mathsf V=(\mathsf h'(J),0)$,
$F=(\partial_JN+\partial_JG,\,-\partial_YG)$ and
$B=(\mathbb JN_2(J)-L_0)\zeta+\mathbb JN_3+\mathbb J\,\partial_\zeta G$. By \ref{P2},
\ref{P3}, for $|\zeta|\le2\rho\le2\rho_1$
\begin{equation}\label{eq:hyp-FB}
 |F|\le C_0|\zeta|^2+\epsilon_2,\qquad|B|\le(\epsilon_1+2C_0\rho)|\zeta|+\epsilon_2,
\end{equation}
the derivatives of $F$ in $(w,\zeta)$ are bounded by $C(\rho+\epsilon_2)$, the derivative of $B$ in
$\zeta$ by $\epsilon_1+C\rho+\epsilon_2$, and its derivatives in $w$ by $C(\rho+\epsilon_2)$. We write
$G=\epsilon_2\,\widehat G$, so that $\|\widehat G\|_{C^{r+6}}\le1$, and for a parameter $e\in\R$ we
replace $G$ by $G_e=\epsilon_2^0\,\mathsf k(e)\,\widehat G$, where $\mathsf k$ is a fixed smooth
function with $\mathsf k(e)=e$ for $|e|\le1$, $|\mathsf k|\le2$ and $|\mathsf k'|\le1$. For
$e=\epsilon_2/\epsilon_2^0$ we recover $G$, and $G_0=0$. Let $\varphi$ be a fixed smooth function on $[0,\infty)$
which is $1$ on $[0,1]$ and $0$ on $[2,\infty)$. We consider the system
\begin{equation}\label{eq:hyp-cut}
 \dot w=\mathsf V(J)+\varphi\bigl(|\zeta|/\rho\bigr)F_e,\qquad\dot e=0,\qquad
 \dot\zeta=L_0\zeta+\varphi\bigl(|\zeta|/\rho\bigr)B_e
\end{equation}
on $\R^{2q}\times\R\times\R^{2q'}$, where $F_e,B_e$ are defined by means of $G_e$. For
$|\zeta|\le\rho$ and $e=\epsilon_2/\epsilon_2^0$ it coincides with the system of\/ $\mathcal H$.

\emph{Step 2: application of Theorem~\ref{thm:graph}.} We choose a splitting
$\R^{2q'}=\mathsf E_-\oplus\mathsf E_+$ invariant under $L_0$ and norms such that \ref{N1}
holds for the restrictions $L_\pm$ of $L_0$, with constants $M,\mu$ depending only on $L_0$.
Let $k=r+3$ and let $\epsilon_0$ be the number \eqref{eq:nh-alpha}. On
$\mathsf E_c=\R^q\times\R^q\times\R\ni c=(Y,J,e)$ we use the norm
$\max(|Y|,M_1|J|,M_1|e|)$ with $M_1\ge1$. The right-hand side of \eqref{eq:hyp-cut} minus
its linear part $L_0\zeta$ is the function $R$ of \eqref{eq:nh-system}. Its derivative
consists of the following parts. The derivative of\/ $\mathsf V$ is $\mathsf h''$ acting from
the $J$-component to the $Y$-component, of norm at most $C_0/M_1$. The derivatives of the
components $Y$ and $\zeta$ of the cut-off terms are bounded by
$C(\epsilon_1+\rho+\epsilon_2^0/\rho)$: by \eqref{eq:hyp-FB} the derivative of the cut-off function,
of size $C/\rho$, is multiplied by $|F|\le C(\rho^2+\epsilon_2^0)$ or by
$|B|\le C(\epsilon_1\rho+\rho^2+\epsilon_2^0)$. The derivatives of the component $J$ are bounded by
$C\epsilon_2^0/\rho$ and are multiplied by $M_1$. The derivatives with respect to $e$ are bounded by
$C\epsilon_2^0/\rho$. Thus
\[
 \|D_uR\|\le\frac{C_0}{M_1}+C\Bigl(\epsilon_1+\rho+\frac{M_1\epsilon_2^0}{\rho}\Bigr).
\]
Moreover $R_\pm(s,c,0)$ is a component of\/ $\mathbb J\,\partial_\zeta G_e(s,w,0)$, so
\ref{N3} holds with $\varrho=C'\epsilon_2^0$, where $C'$ depends only on the chosen norms. We choose
first $M_1$, then $\epsilon_1^0$ and $\rho$, and finally $\epsilon_2^0\le1$, so that
\textup{(i)} the right-hand side of the last display is at most $\epsilon_0$,
\textup{(ii)} the bound $2M\varrho/\mu$ of Theorem~\ref{thm:graph}(b) is at most $\rho/2$ in
the Euclidean norm, and \textup{(iii)} $C_{\mathsf Z}\epsilon_2^0\le c_*$, where $C_{\mathsf Z}$
is the constant of the bound $\|\mathsf Z(s,\cdot)\|_{C^{r+2}}\le C_{\mathsf Z}\epsilon_2$ obtained
below, which does not depend on $\epsilon_2^0$, and $c_*>0$ is the number, depending only on
$q$ and $q'$, which is specified in Step~4. The three conditions remain true when
$\epsilon_2^0$ is decreased. The higher derivatives of $R$ are bounded by constants depending
on the choices of $M_1$, $\epsilon_1^0$ and $\rho$, but not on $\epsilon_2^0\le1$: in the terms
which contain $G_e=\epsilon_2^0\,\mathsf k(e)\,\widehat G$ the negative powers of $\rho$ coming
from the derivatives of the cut-off function are multiplied by $\epsilon_2^0\le1$. The term with $\epsilon_1$ in
the last display comes only from the part
$\varphi(|\zeta|/\rho)\,(\mathbb JN_2(J)-L_0)\,\zeta$ of the vector field: its derivative in
$\zeta$ is at most $(1+2\sup|\varphi'|)\,\epsilon_1$ times a constant of the chosen norms,
while its derivative in $J$ is bounded by $2C_0\rho$. Hence the number $\epsilon_1^0$ can be
chosen depending on $q'$, $r$ and $L_0$ only.

By Theorem~\ref{thm:graph} and Remark~\ref{rem:graph-parameters} the system
\eqref{eq:hyp-cut} has an invariant graph
\[
 \zeta=Z(s,Y,J,e),\qquad|Z|\le\rho/2,
\]
of class $C^{r+3}$ in $(Y,J,e)$ with bounded derivatives. For
$e=0$ the set $\{\zeta=0\}$ is invariant, since $B_0(s,w,0)=0$; hence $Z(s,Y,J,0)=0$ by the
uniqueness. The function $R$ depends on $e$ only through $G_e$, so all its derivatives of
orders at most $k+2$ which contain a differentiation with respect to $e$ are bounded by
$C\epsilon_2^0$, with $C$ independent of $\epsilon_2^0$. Consider, in the proof of
Theorem~\ref{thm:graph}(c), the derivatives of the solutions with respect to the central
variables which contain exactly one differentiation with respect to $e$. For the first
derivative in the direction of $e$, the $e$-component of $u^{(1)}\delta e$ is the constant
$\delta e$, and the difference $v$ of\/ $u^{(1)}\delta e$ and of the constant vector with
this $e$-component and the other components zero solves
$v=\mathcal K\bigl[D_uR(\cdot,u)\,v+\partial_eR(\cdot,u)\,\delta e\bigr]$. For the higher
derivatives of this kind we substitute $v$ plus this constant vector for $u^{(1)}\delta e$ in
the terms of $S_j$; then every term contains a derivative of $R$ with a differentiation with
respect to $e$, or the function $v$, or a derivative of lower order of this kind. By
induction on the order, $v$ and these derivatives are bounded by $C\epsilon_2^0$ in the
weighted spaces of that proof, with $C$ independent of $\epsilon_2^0$; in particular
$|\partial_e\partial_w^iZ|\le C\epsilon_2^0$ for $|i|\le r+2$.
Therefore every derivative $\partial_w^{i}Z$ of order $|i|\le r+2$ with respect
to $w$ satisfies
\[
 \partial^{i}_wZ(s,w,e)=\int_0^e\partial_e\partial^{i}_wZ(s,w,e')\,de',\qquad\text{so that}\quad
 \|Z(s,\cdot,e)\|_{C^{r+2}}\le C\epsilon_2^0\,|e| .
\]
We put $\mathsf Z(s,w)=Z(s,w,\epsilon_2/\epsilon_2^0)$; then
$\|\mathsf Z(s,\cdot)\|_{C^{r+2}}\le C_{\mathsf Z}\epsilon_2$, where $C_{\mathsf Z}$ depends on the
choices of $M_1$, $\epsilon_1^0$, $\rho$, but not on $\epsilon_2^0$. Since $|\mathsf Z|\le\rho/2$, the cut-off is not
active on the graph, which is therefore invariant under the system of\/ $\mathcal H$. A
solution of the latter with $|\zeta(s)|\le\rho$ for all $s$ is a solution of
\eqref{eq:hyp-cut} with bounded $\zeta$, so it lies on the graph. This proves the first
assertion of (a) and the first estimate in \eqref{eq:hyp-Z}; the periodicity follows from
Theorem~\ref{thm:graph}(d). By Theorem~\ref{thm:fibres}(d), applied to \eqref{eq:hyp-cut},
the function $Z$ is of class $C^1$ in all the variables $(s,Y,J,e)$; hence $\mathsf Z$ is of
class $C^1$ in $(s,w)$.

\emph{Step 3: the derivative along the free motion.} Let
$\mathsf D=\partial_s+\mathsf h'(J)\cdot\partial_Y$. For a solution on the graph
$\zeta(s)=\mathsf Z(s,w(s))$; since $\mathsf Z$ is of class $C^1$ (Step~2), differentiation
of this identity gives
\begin{equation}\label{eq:hyp-invariance}
 \mathsf D\mathsf Z=L_0\mathsf Z+B(s,w,\mathsf Z)-D_w\mathsf Z\cdot F(s,w,\mathsf Z).
\end{equation}
The right-hand side is of class $C^{r+1}$ in $w$. The functions
\[
 B(s,w,0)=\mathbb J\,\partial_\zeta G(s,w,0),\qquad
 F(s,w,0)=(\partial_JG,-\partial_YG)(s,w,0)
\]
are bounded by $\epsilon_2$ in $C^{r+5}$. Hence the first estimate in \eqref{eq:hyp-Z} gives
\[
 \|B(s,\cdot,\mathsf Z)\|_{C^{r+1}}+\|F(s,\cdot,\mathsf Z)\|_{C^{r+1}}\le C\epsilon_2 ,
\]
and the second estimate in \eqref{eq:hyp-Z} follows. Thus the derivative of\/ $\mathsf Z$ along the free
motion is small, although $\partial_s\mathsf Z$ and $\mathsf h'\cdot\partial_Y\mathsf Z$ are
not controlled separately.

\emph{Step 4: the forms.} We work on the space of the variables $(s,w)$, which parametrize
the graph, and write $x,P$ for the components of\/ $\mathsf Z(s,w)$. By
\eqref{eq:hyp-invariance} the derivative $\partial_s\mathsf Z$ exists and is of class
$C^{r+1}$ in $w$. Hence the forms considered below have continuous coefficients and
continuous differentials, in which the functions $x,P$ are differentiated in $s$ at most
once; this is sufficient for the formulas which follow, which are obtained first for smooth
approximations of\/ $\mathsf Z$. Let $d_w$ denote the differential with respect to $w$ only,
and let
\[
 \mathfrak a=J\cdot dY,\qquad\mathfrak A=\mathfrak a-\mathsf h\,ds,\qquad
 \mathfrak p=P\cdot dx,\qquad\mathfrak p_w=P\cdot d_wx .
\]
The pull-back of the form $J\cdot dY+P\cdot dx-\mathcal H\,ds$ to the graph is
$\mathfrak A+\mathfrak p-Q\,ds$, where $Q(s,w)=(N+G)(s,w,\mathsf Z(s,w))$. The vector field
$\mathsf D=\partial_s+\mathsf h'\cdot\partial_Y$ satisfies
\begin{equation}\label{eq:hyp-D}
 \iota_{\mathsf D}\,d\mathfrak A=0,\qquad\mathfrak p(\mathsf D)=P\cdot\mathsf Dx .
\end{equation}
By \eqref{eq:hyp-Z} the coefficients of\/ $\mathfrak p_w$ and of\/
$d_w\mathfrak p_w=d_wP\wedge d_wx$ are bounded by $C\epsilon_2^2$ in $C^{r+1}$. For $0\le\tau\le1$ let
$\mathsf X_\tau$ be the vector field tangent to the slices $\{s=\mathrm{const}\}$ which is defined by
\begin{equation}\label{eq:hyp-U}
 \iota_{\mathsf X_\tau}\bigl(d_w\mathfrak a+\tau\,d_w\mathfrak p_w\bigr)=-\mathfrak p_w .
\end{equation}
The form $d_w\mathfrak a=dJ\wedge dY$ is the standard symplectic form, and the coefficients of\/
$d_w\mathfrak p_w$ are sums of products of two first derivatives of $x$ and $P$ with respect
to $w$; these derivatives are bounded by $C_{\mathsf Z}\epsilon_2\le C_{\mathsf Z}\epsilon_2^0\le c_*$
by the condition \textup{(iii)} of Step~2. We take the number $c_*>0$ of that condition,
depending only on $q$ and $q'$, so small that the forms $d_w\mathfrak a+\tau\,d_w\mathfrak p_w$,
$0\le\tau\le1$, are then nondegenerate on the slices, with inverse matrices of norm at most
$2$. Hence $\mathsf X_\tau$ is well defined, and $\|\mathsf X_\tau\|_{C^{r+1}}\le C\epsilon_2^2$. Let $\Psi_{\tau}$ be the flow of the
fields $\mathsf X_\tau$ in the auxiliary time $\tau$, starting from the identity at $\tau=0$; it
preserves $s$, is defined for $0\le\tau\le1$ and satisfies
$\|\Psi_\tau-\id\|_{C^{r+1}}\le C\epsilon_2^2$ on each slice. The fields $\mathsf X_\tau$ are
continuously differentiable also in $s$: by \eqref{eq:hyp-invariance} the derivative
$\partial_s\mathsf Z$ is of class $C^{r+1}$ in $w$ with derivatives continuous in $(s,w)$,
so the mixed derivatives $\partial_s\partial_w\mathsf Z=\partial_w\partial_s\mathsf Z$
exist and are continuous, and the coefficients of\/ $\mathfrak p_w$ and of
$d_w\mathfrak p_w$ are of class $C^1$ in $(s,w)$. Hence $\Psi_\tau$ is of class $C^1$ in
$(s,w)$, and so is the function $\mathfrak G$ defined below. Let
$\mathfrak A_\tau=\mathfrak A+\tau\,\mathfrak p$. By Cartan's formula
\[
 \frac{d}{d\tau}\bigl(\Psi_\tau^*\mathfrak A_\tau\bigr)
 =\Psi_\tau^*\bigl(d(\mathfrak A_\tau(\mathsf X_\tau))
 +\iota_{\mathsf X_\tau}d\mathfrak A_\tau+\mathfrak p\bigr).
\]
The part of the form $\iota_{\mathsf X_\tau}d\mathfrak A_\tau+\mathfrak p$ which does not contain
$ds$ is $\iota_{\mathsf X_\tau}(d_w\mathfrak a+\tau\,d_w\mathfrak p_w)+\mathfrak p_w=0$ by
\eqref{eq:hyp-U}. Hence this form is equal to $b_\tau\,ds$, and the function
$b_\tau$ is obtained by evaluating the form on any vector field whose component along
$\partial_s$ is one. We take $\mathsf D$. By \eqref{eq:hyp-D} the term
$d\mathfrak A(\mathsf X_\tau,\mathsf D)$ vanishes, and
\begin{equation}\label{eq:hyp-b}
 b_\tau=P\cdot\mathsf Dx
 +\tau\bigl[(\mathsf X_\tau P)\cdot\mathsf Dx-\mathsf DP\cdot(\mathsf X_\tau x)\bigr],
\end{equation}
where $\mathsf X_\tau P$ and $\mathsf X_\tau x$ are the derivatives along $\mathsf X_\tau$. By
\eqref{eq:hyp-Z}, $\|b_\tau\|_{C^{r+1}}\le C\epsilon_2^2$. Integrating in $\tau$ and using
$\Psi_\tau^*ds=ds$ we obtain
\[
 \Psi_1^*(\mathfrak A+\mathfrak p-Q\,ds)=\mathfrak a-\widehat{\mathcal H}\,ds+d\mathfrak G,
 \qquad
 \widehat{\mathcal H}=\mathsf h+Q\circ\Psi_1-\int_0^1b_\tau\circ\Psi_\tau\,d\tau,
\]
with $\mathfrak G=\int_0^1\Psi_\tau^*(\mathfrak A_\tau(\mathsf X_\tau))\,d\tau$. This is
\eqref{eq:hyp-form} with $\Psi_s=\Psi_1(s,\cdot)$. Note that $\mathsf h$ is not composed with
$\Psi_1$: the shift of the coordinates, of size $\epsilon_2^2$, is never multiplied by the possibly
large derivative of\/ $\mathsf h$. The function $\widehat{\mathcal H}$ has the regularity
stated in (b), because $Q$, $\mathsf Dx$, $\mathsf DP$ (by \eqref{eq:hyp-invariance}) and the
fields $\mathsf X_\tau$ are continuous and of class $C^{r+1}$ in $w$, with derivatives
continuous in $(s,w)$, and so are the flows $\Psi_\tau$. If\/ $\mathcal H$ is periodic in $s$
or in some of the variables $Y$, then so are $\mathsf Z$, the coefficients of the forms
$\mathfrak p_w$ and $d_w\mathfrak p_w$, the fields $\mathsf X_\tau$ and the functions $Q$ and
$b_\tau$, while $J$, $\mathfrak a$ and $\mathsf h$ do not change under these translations; hence
the flows $\Psi_\tau$ commute with the translations, and $\Psi_s-\id$, $\mathfrak G$ and
$\widehat{\mathcal H}-\mathsf h$ are periodic, and so is the function
$G_2=\widehat{\mathcal H}-\mathsf h-G(\cdot,0)$ of Step~5.

\emph{Step 5: the restricted Hamiltonian.} Since $N$ has a zero of the second order at
$\zeta=0$,
\[
 Q-G(s,w,0)=N(\mathsf Z,J)+\bigl(G(s,w,\mathsf Z)-G(s,w,0)\bigr)
\]
is bounded by $C\epsilon_2^2$ in $C^{r+2}$, and the composition with $\Psi_1$ changes $Q$ and
$G(s,\cdot,0)$ by $O(\epsilon_2^3)$ in $C^{r+1}$. Together with the bound for $b_\tau$ this gives
\eqref{eq:hyp-restricted}.

It remains to show that the restricted system is the Hamiltonian system of\/
$\widehat{\mathcal H}$. On the extended phase space the vector field
$\partial_s+X_{\mathcal H}$, where $X_{\mathcal H}$ is the Hamiltonian vector field of\/
$\mathcal H$, spans the kernel of the differential of the form
$J\cdot dY+P\cdot dx-\mathcal H\,ds$. It is tangent to the graph, so its restriction lies in
the kernel of the differential of the pulled-back form. By \eqref{eq:hyp-form} this kernel
is spanned by $\partial_s+X_{\widehat{\mathcal H}}$ in the coordinates $(s,\hat w)$, because
$d\hat J\wedge d\hat Y$ is nondegenerate on the slices; both fields have the component one
along $\partial_s$, so they coincide.
\end{proof}

\begin{remark}\label{rem:hyp}
\begin{enumerate}[label=\textup{(\arabic*)},leftmargin=*]
\item \emph{Fibres.} Theorem~\ref{thm:fibres}, applied to the system \eqref{eq:hyp-cut},
provides strong stable and unstable fibres of dimension $q'$ at every point of the graph.
They are of class $C^{r+2}$ and are graphs over the stable and the unstable subspaces of
$L_0$. By Theorem~\ref{thm:fibres}(b) their slopes, measured in the norms of Step~2, are at
most $8M^2\epsilon/\mu$, where $\epsilon\le\epsilon_0$ is the bound for $\|D_uR\|$ obtained
in Step~2. This bound is not small in general; it is at most a given number $\kappa>0$ if
$M_1$ is chosen large and $\epsilon_1^0$, $\rho$ and $M_1\epsilon_2^0/\rho$ small, depending
also on $\kappa$, and then the numbers of the theorem depend also on $\kappa$.
A solution of the system of\/ $\mathcal H$ which stays in $\{|\zeta|\le\rho\}$ for
$s\ge s_0$ and approaches a solution on the graph exponentially with rate at least
$\mu/4$ lies on the strong stable fibres of the latter.
\item \emph{Extension.} In the applications the hypotheses \ref{P1}--\ref{P3} hold only on a
bounded domain of the variables $J$. The functions are then extended to all $J$ by means of
cut-off functions, and the conclusions are used for the solutions which stay in the smaller
domain where nothing has been changed; the uniqueness in (a) refers to such solutions.
\item \emph{Loss of derivatives.} The theorem uses $r+6$ derivatives of the Hamiltonian and
controls the graph in $C^{r+2}$ and the restricted Hamiltonian in $C^{r+1}$. The elimination
will be applied at most twice in succession. All the perturbations considered in this paper
are analytic or are smooth functions chosen by us, so any finite number of derivatives is
available at the beginning; the orders needed at the end are fixed in the parts where the
restricted systems are studied.
\item\label{rem:hyp-N} \emph{A more general unperturbed part.} The theorem and its proof
remain valid if the function $N$ depends also on $s$ and on $Y$, provided that it is
continuous, of class $C^{r+6}$ in $(w,\zeta)$ with derivatives of orders at most $r+6$
bounded by $C_0$ and continuous in all the variables, and
\[
 N(s,w,0)=0,\qquad\partial_\zeta N(s,w,0)=0,\qquad
 \bigl\|\mathbb J\,\partial^2_\zeta N(s,w,0)-L_0\bigr\|\le\epsilon_1
\]
for all $(s,w)$. Indeed, $N$ enters the proof only through the bounds \eqref{eq:hyp-FB} and
their analogues for the derivatives, where now $F$ contains also the term $-\partial_YN$,
through the invariance of the set $\{\zeta=0\}$ for $G=0$, and through the fact that
$N$ has a zero of the second order at $\zeta=0$; all this holds under the stated
conditions. The term $-\partial_YN$ of the $J$-component of $F$ and its derivatives are
bounded by $C\rho$ on the support of the cut-off, and in the estimate of Step~2 they are
multiplied by $M_1$. Thus, in this more general situation, the term $C\,M_1\rho$ has to be
added to the right-hand side of the display of Step~2, and the quantity $M_1\rho$ to the
list of the small quantities in (1); this is compatible with the order of the choices,
$\rho$ being chosen after $M_1$. This form is used in Part~VI, where the kept pair consists of the phase and
the action of a family of periodic orbits and the normal form of the eliminated pairs is
autonomous only to the second order.
\end{enumerate}
\end{remark}

\section{The full node}\label{sec:fullnode}

Let $p_*\in D$ be a rational regular point with $H(p_*)=E_*$; in the applications $p_*$ is a
node of a route. At $p_*$ the unperturbed torus is foliated by periodic orbits, the resonance
module $\Gamma_{p_*}$ has rank $m=n-1$, and after one turn of a suitable clock all the other
angles return to their initial values. In this section we compute the reduced system of
$H+F$ near $p_*$ in the natural unit of action $\sqrt\lambda$, where $\lambda$ is the size of
the perturbation. In this unit all the $m$ pairs of conjugate variables other than the clock
and the energy take part in the model, which is a mechanical system on $\T^m$; therefore we
speak of a \emph{full node}. The construction is used directly at the nodes for $n=3$ and at
the old-wall nodes for all $n$; at the free turns for $n\ge4$ a different normal form is
used, in which the common pairs are eliminated first \textup{(}Section~\ref{sec:freeturn}\textup{)}.

\subsection{The node chart and the moving centre}\label{ss:node-chart}
A \emph{node chart} at $p_*$ is an integer clock chart $M$ near $p_*$ whose first $m$ rows
form a basis of\/ $\Gamma_{p_*}$. Such charts exist, because $\Gamma_{p_*}$ is a saturated
lattice of rank $m$, and by Lemma~\ref{lem:node-clock}(a) all the frequencies of a node chart
vanish at $p_*$. We use the notation of
Section~\ref{ss:level-function}: the angles $(x,t)\in\T^m\times\T$, the actions $(z,P)$, the
level function $h(z,E)$, the ball $\Ball_*$ and the interval $\cI_*$. Thus
\[
 h_z(z_*,E_*)=0,\qquad Q_*:=h_{zz}(z_*,E_*)\quad\text{is nondegenerate.}
\]
By Lemma~\ref{lem:level}(c), $Q_*$ is the matrix of the form $\cQ_{p_*}/\nu(p_*)$ in the
basis of\/ $\Gamma_{p_*}$ formed by the first $m$ rows of $M$.

\begin{lemma}[the centre]\label{lem:centre}
After decreasing $\rho_0$ and then replacing $\cI_*$ by a smaller interval with the centre
$E_*$, there is an analytic function $E\mapsto z_E$, $E\in\cI_*$, such that $z_{E_*}=z_*$,
\[
 h_z(z_E,E)=0,\qquad|z_E-z_*|\le C|E-E_*|\le\rho_0/2 ,
\]
and $z_E$ is the only solution of the equation $h_z(z,E)=0$ in $\Ball_*$. The point $p_E$
with the coordinates $(z_E,-h(z_E,E))$ is the point of the level $E$ near $p_*$ with the same
frequency direction as $p_*$.
\end{lemma}

\begin{proof}
Apply the implicit function theorem to $h_z(z,E)=0$; recall that $h_z$ is the vector of the
frequencies and that $Q_*=h_{zz}(z_*,E_*)$ is nondegenerate. First $\rho_0$ is decreased so
that $\|h_{zz}(z,E)-Q_*\|\le\frac12\|Q_*^{-1}\|^{-1}$ on $\Ball_*\times\cI_*$. Then $h_{zz}$
is invertible there, and for $z,z'\in\Ball_*$ the mean value inequality on the convex set
$\Ball_*$ gives
$|h_z(z,E)-h_z(z',E)-Q_*(z-z')|\le\frac12\|Q_*^{-1}\|^{-1}|z-z'|\le\frac12|Q_*(z-z')|$;
hence $h_z(\cdot,E)$ has at most one zero in $\Ball_*$. Then the interval of energies is
chosen so short that the solution $z_E$ given by the implicit function theorem is defined on
it and $C|E-E_*|\le\rho_0/2$, where $C$ bounds $|\partial_Ez_E|=|h_{zz}^{-1}h_{zE}|$.
\end{proof}

Thus $p_E$ is the continuation of the node to the level $E$ in the sense of
Proposition~\ref{prop:continuation}. We call $z_E$ the \emph{centre}. It is essential that the
centre depends on the energy; see Remark~\ref{rem:frozen-centre}.

\subsection{The normal form}\label{ss:node-normal}
Let $B_*$ be a real function of class $C^{r+4}$ on $\T^n\times\mathcal N_*$, the
\emph{reference perturbation}. With the reduction \eqref{eq:reduction-op} we put
\begin{equation}\label{eq:node-potential}
 V_*(x,t)=(\mathsf r_{E_*}B_*)(x,t,z_*),\qquad\bar V_*(x)=\int_0^1V_*(x,t)\,dt,\qquad
 U_*(x,t)=\int_0^t\bigl(V_*(x,\tau)-\bar V_*(x)\bigr)\,d\tau .
\end{equation}
The function $U_*$ is periodic in all its arguments. The \emph{model at the node} is the
autonomous Hamiltonian
\begin{equation}\label{eq:node-model}
 K_*(x,J)=\tfrac12\,J\cdot Q_*J+\bar V_*(x),\qquad(x,J)\in\T^m\times\R^m .
\end{equation}
Since $x_i=k_i\cdot\theta$ and the rows $k_1,\dots,k_m$ span $\Gamma_{p_*}$, the average over
the clock keeps exactly the harmonics of $B_*$ which are resonant at $p_*$:
\[
 \bar V_*(x)=\frac1{\nu(p_*)}\sum_{k\in\Gamma_{p_*}}\widehat B_*(k,p_*)\,e^{2\pi ik\cdot\theta},
\]
where $\widehat B_*(k,p)$ are the Fourier coefficients of $B_*(\cdot,p)$. Note that the
model is determined by the values of $B_*$ at the point $p_*$ of the space of actions.

\begin{theorem}[normal form at a full node]\label{thm:fullnode}
Let $r\ge0$, $\rho>0$ and $C_B>0$. There are $\lambda_0>0$ and $C$, depending only on these
numbers and on the chart, with the following property. Let $B_*$, $B$ be real functions on
$\T^n\times\mathcal N_*$ with $\|B_*\|_{C^{r+4}},\|B\|_{C^{r+4}}\le C_B$, let
$0<\lambda\le\lambda_0$, $\delta=\sqrt\lambda$ and $E\in\cI_*$. In the variables $(x,J)$ and
the time $s$ defined by
\begin{equation}\label{eq:node-variables}
 z=z_E+\delta\bigl(J-\delta\,\partial_xU_*(x,t)\bigr),\qquad s=\delta\,t ,
\end{equation}
the reduced system of $H+\lambda B$ on the level $E$ is, for $|J|\le\rho$, the Hamiltonian
system with respect to $dJ\wedge dx$ with a Hamiltonian $K(x,s,J)$ of period $\delta$ in $s$
such that
\begin{equation}\label{eq:node-estimate}
 \|K-K_*\|_{C^r}\le C\bigl(\delta+|E-E_*|+\|B-B_*\|_{C^{r+1}}\bigr).
\end{equation}
Moreover, with $h_F$ the reduced Hamiltonian of $F=\lambda B$,
\begin{equation}\label{eq:node-form}
 \frac{z\cdot dx-h_F\,dt}{\delta}=J\cdot dx-K\,ds+\frac{z_E\cdot dx}{\delta}
 -\frac{h(z_E,E)\,ds}{\delta^2}-\delta\,dU_* .
\end{equation}
\end{theorem}

\begin{proof}
We take $\lambda_0$ so small that $\delta(\rho+1)\le\rho_0/2$ and
$\delta\,\|\partial_xU_*\|_{C^0}\le1$; then by Lemma~\ref{lem:centre} the points
$z_E+\delta I$ with $|I|\le\rho+1$ lie in $\Ball_*$, and $|J|\le\rho$ implies
$|J-\delta\,\partial_xU_*|\le\rho+1$. By Lemma~\ref{lem:level-F}, applied with $r+1$ in place
of $r$, for small $\lambda$ the reduced Hamiltonian is
\[
 h_F=h+\lambda\,B_E+\lambda^2R_2,\qquad B_E=\mathsf r_EB,\qquad\|R_2\|_{C^{r+1}}\le C .
\]
By Lemma~\ref{lem:rescaling} with $z_0=z_E$, $c_0=h(z_E,E)$ and $d=\delta$ the system
becomes, in the variables $(x,I)$, $z=z_E+\delta I$, the Hamiltonian system with
\[
 K_1(x,s,I)=\frac{h(z_E+\delta I,E)-h(z_E,E)}{\delta^2}+B_E(x,t,z_E+\delta I)
 +\delta^2R_2(x,t,z_E+\delta I,E) .
\]
Since $h_z(z_E,E)=0$, Taylor's formula gives for $|I|\le\rho+1$
\[
 \frac{h(z_E+\delta I,E)-h(z_E,E)}{\delta^2}=\tfrac12\,I\cdot h_{zz}(z_E,E)I+\delta\,T_3(I),
\]
where $T_3$ is bounded with all its derivatives. Every derivative with respect to $I$ of a
function of $z_E+\delta I$ produces a factor $\delta$. Hence
\[
 \bigl\|K_1-\tfrac12\,I\cdot h_{zz}(z_E,E)I-B_E(\cdot,\cdot,z_E)\bigr\|_{C^{r+1}}\le C\delta .
\]
By Lemma~\ref{lem:centre}, $\|h_{zz}(z_E,E)-Q_*\|\le C|E-E_*|$, and
\[
 \|B_E(\cdot,\cdot,z_E)-V_*\|_{C^{r+1}}
 \le\|\mathsf r_E(B-B_*)\|_{C^{r+1}}+C|E-E_*|\,\|B_*\|_{C^{r+2}}
 \le C\bigl(\|B-B_*\|_{C^{r+1}}+|E-E_*|\bigr).
\]
Thus $K_1=\frac12I\cdot Q_*I+V_*(x,t)+R_3$ with $\|R_3\|_{C^{r+1}}$ bounded by the right-hand
side of \eqref{eq:node-estimate}. Finally we apply Lemma~\ref{lem:shift} with
$S(x,s)=-\delta\,U_*(x,s/\delta)$: the change $I=J-\delta\,\partial_xU_*$ leads to
\[
 K(x,s,J)=K_1(x,s,J-\delta\,\partial_xU_*)-\partial_tU_*(x,t)
 =\tfrac12\,J\cdot Q_*J+\bar V_*(x)+R_3+O(\delta),
\]
because $\partial_tU_*=V_*-\bar V_*$; the last term is bounded by $C\delta$ in $C^r$ for
$|J|\le\rho$. The identity \eqref{eq:node-form} is the composition of those of
Lemmas~\ref{lem:rescaling} and~\ref{lem:shift}.
\end{proof}

\begin{remark}[the centre must move]\label{rem:frozen-centre}
If in \eqref{eq:node-variables} the centre $z_E$ is replaced by the fixed point $z_*$, the
Hamiltonian acquires the term $\delta^{-1}h_z(z_*,E)\cdot I$, of size $|E-E_*|/\delta$, which
is not small on a fixed interval of energies when $\delta\to0$. For example, the function
$H=(P+z^2/2)/(1-z)$ of two variables has a positive clock near the origin and the level
function $h=z^2/2+Ez-E$; with $E_*=0$ and the frozen centre $z_*=0$ the additional term is
$EI/\delta$. In the proof of the main theorems the energy is chosen after the perturbation,
in a set which depends on it, and the estimates must hold on an interval of energies which is
fixed before $\lambda$ tends to zero. This is why all the charts of this part are centred at
the current level.
\end{remark}

\begin{remark}\label{rem:node-comments}
\begin{enumerate}[label=\textup{(\arabic*)},leftmargin=*]
\item \emph{No small divisors.} The dependence of the leading term on the clock is removed by
the explicit shift \eqref{eq:node-variables}. No division by frequencies is involved: at a
full node the clock is the only fast angle, and the average over it keeps the whole resonant
part of the perturbation, with the coefficients it has at the node.
\item \emph{Position.} In the original actions
$z=z_E+\delta J+O(\delta^2)$ and $P=-h(z_E,E)+O(\delta^2)$ on the set $|J|\le\rho$. Thus a
fixed compact set of the model corresponds to a neighbourhood of the point $p_E$ of radius of
order $\delta$.
\item \emph{Time and sign.} If $K_*=\pm c\,K_{\mathrm{mod}}+\mathrm{const}$ with $c>0$, we
use the time $cs$ and divide the Hamiltonian by $c$. The period becomes $c\,\delta$, and the
model is $\pm K_{\mathrm{mod}}$. In the case of the sign minus the model is run backwards;
therefore the statements about the models will be proved for both directions of time.
\item \emph{Perturbations in $\cA_\sigma$.} If $B_*,B\in\cA_\sigma$, the norms in the
hypotheses and in \eqref{eq:node-estimate} are bounded by the norm of\/ $\cA_\sigma$, by
\eqref{eq:real-norms}. If $F=aw$ with $\|w\|=1$ and $w_*=B_*/\|B_*\|$, we take
$\lambda=a/\|B_*\|$ and $B=\|B_*\|\,w$; then the right-hand side of
\eqref{eq:node-estimate} is $C(\sqrt\lambda+|E-E_*|+\|w-w_*\|)$. Thus the model at the node
is determined by $B_*$, that is, by the direction $w_*$ once the normalization $\|B_*\|$ is
fixed, and the estimate is uniform in a sector around $w_*$.
\item \emph{Dependence on the perturbation.} For a fixed $\delta$ and fixed functions $z_E$
and $U_*$ the Hamiltonian $K$ is obtained from $F$ and $E$ by solving the equation
\eqref{eq:level-F} and by explicit substitutions. Hence, as a function with values in $C^r$,
it is continuously differentiable with respect to $F\in\cA_\sigma$ and $E$. The
decomposition $F=\lambda B$ with $\lambda$ proportional to $\|F\|$ is used only for the
estimates; when variations of $F$ are considered, $\lambda$ is kept fixed.
\item \emph{Only the values at the node matter.} The model \eqref{eq:node-model} depends on
$B_*$ only through the function $B_*(\cdot,p_*)$ on $\T^n$. Hence, if $B=B_*+B'$, where
$B'$ vanishes on $\T^n\times\{p_*\}$ and $\|B'\|_{C^{r+4}}\le C_B$, the theorem can be
applied with $B$ itself as the reference perturbation: the model is the same, and the
error is $C(\delta+|E-E_*|)$, although $B'$ need not be small. This will be used for the
part of the perturbation which is prescribed away from the nodes.
\end{enumerate}
\end{remark}

\subsection{Elimination of the senior pair}\label{ss:senior-pair}
At the nodes of a route the model \eqref{eq:node-model} has a special structure
\textup{(}Part~V\textup{)}: one of the angles, the \emph{senior} one, enters a potential which
dominates the rest. Near the saddle of this potential the senior pair is hyperbolic and can be
eliminated. We state the result in the form in which it is used.

Let the first row of the node chart be distinguished, and write
$x=(x_1,y)\in\T\times\T^l$ and $J=(I,J')\in\R\times\R^l$ for the corresponding angles and
actions. As in \eqref{eq:wall-block} and \eqref{eq:wall-node-form} we write
\begin{equation}\label{eq:senior-kinetic}
 \tfrac12\,J\cdot Q_*J=\tfrac{\mathsf A}2\,(I+b\cdot J')^2+\tfrac12\,J'\cdot\mathsf DJ',\qquad
 \mathsf A\ne0,
\end{equation}
with a vector $b\in\R^l$ and a symmetric matrix $\mathsf D$. On a lift of the angle $x_1$ the
variables
\begin{equation}\label{eq:senior-separation}
 P_1=I+b\cdot J',\qquad\hat y=y-b\,x_1
\end{equation}
satisfy $I\,dx_1+J'\cdot dy=P_1\,dx_1+J'\cdot d\hat y$.

\begin{proposition}\label{prop:senior}
Let $r\ge1$, $\rho>0$, $\rho_1>0$, and let $K(x,s,J)$ be a Hamiltonian of the form
\[
 K=\tfrac{\mathsf A}2\,(I+b\cdot J')^2+\tfrac12\,J'\cdot\mathsf DJ'+\mathsf V(x_1)
 +\eta\,\mathsf W(x_1,y)+R(x,s,J),
\]
defined for $|x_1|<3\rho_1$, $|I+b\cdot J'|<3\rho_1$, $|J'|\le2\rho$, where $\mathsf V$ has a
critical point at $x_1=0$ with $\mathsf A\,\mathsf V''(0)<0$,
$\|\mathsf V\|_{C^{r+6}}+\|\mathsf W\|_{C^{r+6}}\le C_1$, $0<\eta\le1$ and
$\|R\|_{C^{r+6}}\le\xi$. There are positive numbers $\rho_2$, $\xi_0$ and $C$, depending only
on $r,\rho,\rho_1,C_1$, $\mathsf A,b,\mathsf D$ and $\mathsf V''(0)$, such that if
$\eta+\xi\le\xi_0$, then:
\begin{enumerate}[label=\textup{(\alph*)},leftmargin=*]
\item every solution which satisfies $|x_1|+|P_1|\le\rho_2$ and $|J'|\le\rho$ for all times
lies on an invariant graph $(x_1,P_1)=\mathsf Z(s,\hat y,J')$, with
$\|\mathsf Z\|_{C^{r+2}}\le C(\eta+\xi)$;
\item in suitable coordinates $(\hat Y,\hat J)$ on the graph, which differ from
$(\hat y,J')$ by at most $C(\eta+\xi)^2$ in $C^{r+1}$, the restricted system is, for
$|\hat J|\le\rho/2$, Hamiltonian with respect to $d\hat J\wedge d\hat Y$ with the Hamiltonian
\[
 \tfrac12\,\hat J\cdot\mathsf D\hat J+\eta\,\mathsf W(0,\hat Y)+R\big|_{x_1=0,\,P_1=0}
 +G_2,\qquad\|G_2\|_{C^{r+1}}\le C(\eta+\xi)^2 ,
\]
up to an additive constant.
\end{enumerate}
\end{proposition}

\begin{proof}
In the variables \eqref{eq:senior-separation} the Hamiltonian is
$\mathsf h(J')+N(\zeta)+G$ with $\mathsf h=\frac12J'\cdot\mathsf DJ'$,
$\zeta=(x_1,P_1)$, $N=\frac{\mathsf A}2P_1^2+\mathsf V(x_1)-\mathsf V(0)$ and
$G=\eta\,\mathsf W(x_1,\hat y+b\,x_1)+R$. The function $N$ has a zero of the second order at
$\zeta=0$, and the linearization $\dot x_1=\mathsf AP_1$, $\dot P_1=-\mathsf V''(0)x_1$ is
hyperbolic because $\mathsf A\mathsf V''(0)<0$. We extend $R$ to all values of $J'$,
multiplying it by a cut-off function which is equal to one for $|J'|\le\rho$ and vanishes
for $|J'|\ge2\rho$; then \ref{P1}--\ref{P3} hold with $\epsilon_2\le C(\eta+\xi)$ and
$\epsilon_1=0$, the operator $L_0$ being that of the linear system written above. The
statements follow from Theorem~\ref{thm:hyp} and Remark~\ref{rem:hyp}(2), since
$G=\eta\mathsf W(0,\hat y)+R$ at $\zeta=0$.
\end{proof}

If $\rho_1\le\frac16$, the variables \eqref{eq:senior-separation} form an injective chart on
the domain of the proposition. Indeed, there $|x_1|<3\rho_1\le\frac12$, so for two of its
points with the same image in the variables $(x,J)$ of the node chart the values of $x_1$
differ by an integer of absolute value less than one, hence coincide, and then
\eqref{eq:senior-separation} gives the same $P_1$ and $\hat y$. This value of $\rho_1$ is
taken when the proposition is applied to the strips along the old walls
\textup{(}Section~\ref{ss:nodes-saddle}\textup{)}, so that the first chart of the
restricted chart is injective, as Section~\ref{ss:ring-restricted} requires.

Thus, if $\xi\le\eta^2$, the restricted system is the mechanical system
$\frac12\hat J\cdot\mathsf D\hat J+\eta\,\mathsf W(0,\hat Y)$ up to an error of order
$\eta^2$. It is brought to a form which does not depend on $\eta$ by one more rescaling: if
$\mathsf D=d_0\,\mathsf G_0$ with a number $d_0>0$, then in the variables
\begin{equation}\label{eq:second-scaling}
 \hat J=\sqrt{\eta/d_0}\;\mathsf p,\qquad s'=\sqrt{d_0\,\eta}\;s
\end{equation}
the Hamiltonian is, by Lemma~\ref{lem:rescaling} with the constants $\sqrt{\eta/d_0}$ and
$\sqrt{d_0\eta}$,
\[
 \tfrac12\,\mathsf p\cdot\mathsf G_0\,\mathsf p+\mathsf W(0,\hat Y)+O(\eta)
\]
on every fixed compact set of the variable $\mathsf p$, and the period of the time dependence
becomes $\sqrt{d_0\eta}$ times the previous one. At an old-wall node the senior row is the
old row. By Lemma~\ref{lem:datum}(c),(d) and Lemma~\ref{lem:node-clock}(a), in the node chart
whose rows are the old row, the rows of the integer datum and a clock, the matrices in
\eqref{eq:senior-kinetic} are
\[
 \mathsf A=q_V\,A,\qquad\mathsf D=q_V\,VSV^t,\qquad q_V=|\det V| ,
\]
and $b$ is the coupling vector of the integer datum. By \ref{W4}, with $d_0$ equal to $q_V$
times the number denoted by $d$ in \ref{W4}, the matrix $\mathsf G_0=\mathsf D/d_0$ is
$\varepsilon$-close to $\sign(A)\,\mathsf G$, where $\mathsf G$ is the prescribed matrix of
Definition~\ref{def:tolerance}, and $|\mathsf A|/d_0<\varepsilon$.

\section{Edge charts}\label{sec:edges}

Along an edge of a route $l=n-2$ resonances hold, the corresponding \emph{strong} angles are
slow, and one \emph{weak} angle rotates with respect to the clock with the weak frequency
$\Omega$ of Lemma~\ref{lem:edge}. In this section we describe the charts in which a piece of
an edge is studied: the unit of action is $d$, the strong pairs are close to a saddle of a
strong potential and are eliminated by Theorem~\ref{thm:hyp}, and the weak pair performs a
motion with twist, superposed on a rotation which is fast in the rescaled time. The charts
are centred at a point of the edge on the current energy level. We also compare them with
the chart of a node from which the edge issues; the place where the two descriptions are
matched is called a \emph{far cut}.

\subsection{The edge chart}\label{ss:edge-chart}
We begin with a statement about a function of the actions only. Let $q'\ge1$ and let
$\mathsf h(u,v)$ be a real function of class $C^{r+3}$ on a neighbourhood of a compact subset
of\/ $\R\times\R^{q'}$, with $\mathsf h_{vv}$ invertible. The variable $u$ is the \emph{weak}
action, $v$ are the \emph{strong} actions, and the conjugate angles are $y\in\T$ and
$\psi\in\T^{q'}$. A \emph{critical branch} is a curve $v=v_h(u)$ such that
$\mathsf h_v(u,v_h(u))=0$. Along it we put
\[
 \Omega(u)=\mathsf h_u(u,v_h(u)),\qquad\text{so that}\quad
 v_h'=-\mathsf h_{vv}^{-1}\mathsf h_{vu},\qquad
 \Omega'=\mathsf h_{uu}-\mathsf h_{uv}\mathsf h_{vv}^{-1}\mathsf h_{vu}.
\]
If\/ $\mathsf h$ is the level function $h(\cdot,E)$ in a clock chart adapted to a rational
plane $\Pi$ \textup{(}Definition~\ref{def:edge}\textup{)}, where $v=I$ are the strong actions
and $u=J$ is the weak action, then the critical branch is the edge of\/ $\Pi$ on the level
$E$, the function $\Omega$ is its weak frequency and $\Omega'$ is its twist
\textup{(}Lemma~\ref{lem:edge}\textup{)}.

\begin{lemma}[edge chart]\label{lem:edge-chart}
Let $u_b$ be a point of the critical branch, $v_b=v_h(u_b)$, and
\[
 L=v_h'(u_b)\in\R^{q'},\qquad\Omega_b'=\Omega'(u_b),\qquad\Omega_b=\Omega(u_b),\qquad
 \mathsf K=\mathsf h_{vv}(u_b,v_b).
\]
Let $d>0$ and $\psi_*\in\R^{q'}$, and on a lift of the angles $\psi$ put
\begin{equation}\label{eq:edge-variables}
 Y=y+L\cdot(\psi-\psi_*),\qquad j=\frac{u-u_b}{d},\qquad
 P=\frac{v-v_b-L\,(u-u_b)}{d}.
\end{equation}
Then
\begin{equation}\label{eq:edge-form}
 u\,dy+v\cdot d\psi=d\,\bigl(j\,dY+P\cdot d\psi\bigr)+u_b\,dy+v_b\cdot d\psi ,
\end{equation}
and for every $\rho>0$ there are $d_1>0$ and $C$, depending only on $r$, $\rho$, the norm
of\/ $\mathsf h$ in $C^{r+3}$, a bound for $\mathsf h_{vv}^{-1}$ and the distance from
$(u_b,v_b)$ to the boundary of the domain of\/ $\mathsf h$, such that for $d\le d_1$ and
$|j|,|P|\le\rho$
\begin{equation}\label{eq:edge-kinetic}
 \frac{\mathsf h(u,v)-\mathsf h(u_b,v_b)}{d^2}
 =\frac{\Omega_b}{d}\,j+\tfrac12\,\Omega_b'\,j^2+\tfrac12\,P\cdot\mathsf KP+d\,T,\qquad
 \|T\|_{C^r}\le C .
\end{equation}
\end{lemma}

\begin{proof}
The identity \eqref{eq:edge-form} follows from $dY=dy+L\cdot d\psi$. For
\eqref{eq:edge-kinetic} we substitute $u=u_b+dj$, $v=v_b+d(Lj+P)$ into Taylor's formula at
$(u_b,v_b)$. The linear terms are $d\,\Omega_bj$, because $\mathsf h_v=0$ and
$\mathsf h_u=\Omega_b$ at this point. The quadratic terms are
\[
 d^2\Bigl[\tfrac12\,j^2\bigl(\mathsf h_{uu}+2\mathsf h_{uv}L+L\cdot\mathsf h_{vv}L\bigr)
 +j\,(\mathsf h_{vu}+\mathsf h_{vv}L)\cdot P+\tfrac12\,P\cdot\mathsf h_{vv}P\Bigr].
\]
Since $\mathsf h_{vv}L=-\mathsf h_{vu}$, the mixed term vanishes and the coefficient of
$j^2/2$ is $\mathsf h_{uu}+\mathsf h_{uv}L=\Omega'(u_b)$. The remainder is $d^3$ times an
integral of the third derivatives of\/ $\mathsf h$, evaluated on the vector $(j,Lj+P)$; it
is defined if\/ $d$ is so small that the segment from $(u_b,v_b)$ to $(u,v)$ lies in the
domain, and it is bounded in terms of the indicated quantities, since
$|L|\le\|\mathsf h_{vv}^{-1}\|\,\|\mathsf h_{vu}\|$.
\end{proof}

Thus in the edge chart the weak pair $(Y,j)$ and the strong pairs $(\psi,P)$ are decoupled up
to terms of order $d$; the weak pair carries the fast rotation with velocity $\Omega_b/d$ and
the twist $\Omega_b'$. The angle $Y$ differs from $y$ by a combination of the strong angles and is
defined only on a lift of the latter; this is sufficient, because the strong angles will stay
near a saddle.

\subsection{The graph over an edge}\label{ss:edge-graph}

\begin{proposition}\label{prop:edge-graph}
Let $r\ge1$, $\rho>0$, $\rho_1>0$, and let
\[
 K=\frac{\Omega_b}{d}\,j+\tfrac12\,\Omega_b'\,j^2+\tfrac12\,P\cdot\mathsf KP+V_s(\psi)+G(Y,\psi,s,j,P)
\]
be a Hamiltonian with respect to $dj\wedge dY+dP\wedge d\psi$, defined for
$|\psi-\psi_*|<3\rho_1$, $|P|<3\rho_1$, $|j|\le2\rho$ and periodic in $Y$, where
$\Omega_b\in\R$, $d>0$, $|\Omega_b'|\le C_1$, $\mathsf K$ is an invertible symmetric matrix, $V_s$
is a function with a critical point at $\psi_*$ such that the matrix
$-\mathsf K\,V_s''(\psi_*)$ has no eigenvalues on the half-line $(-\infty,0]$,
$\|V_s\|_{C^{r+6}}\le C_1$, and $\|G\|_{C^{r+6}}\le\xi$. There are positive numbers $\rho_2$,
$\xi_0$ and $C$, depending only on $r,\rho,\rho_1,C_1,\mathsf K$ and $V_s''(\psi_*)$, and
\emph{not} on $\Omega_b$ and $d$, such that if\/ $\xi\le \xi_0$, then:
\begin{enumerate}[label=\textup{(\alph*)},leftmargin=*]
\item every solution which satisfies $|\psi-\psi_*|+|P|\le\rho_2$ and $|j|\le\rho$ for all
times lies on an invariant graph $(\psi-\psi_*,P)=\mathsf Z(s,Y,j)$, with
$\|\mathsf Z\|_{C^{r+2}}\le C\xi$;
\item in coordinates $(\hat Y,\hat\jmath)$ on the graph, which differ from $(Y,j)$ by at
most $C\xi^2$ in $C^{r+1}$, the restricted system is, for $|\hat\jmath|\le\rho/2$,
Hamiltonian with respect to $d\hat\jmath\wedge d\hat Y$ with the Hamiltonian
\[
 \frac{\Omega_b}{d}\,\hat\jmath+\tfrac12\,\Omega_b'\,\hat\jmath^{\,2}+G\big|_{\psi=\psi_*,\,P=0}+G_2,
 \qquad\|G_2\|_{C^{r+1}}\le C\xi^2 ,
\]
up to an additive constant. In particular
\begin{equation}\label{eq:edge-motion}
 \frac{d\hat Y}{ds}=\frac{\Omega_b}{d}+\Omega_b'\,\hat\jmath+O(\xi),\qquad
 \frac{d\hat\jmath}{ds}=O(\xi),
\end{equation}
with errors bounded in $C^r$.
\end{enumerate}
The constants can be taken the same for all\/ $\mathsf K$ and $V_s''(\psi_*)$ in a
sufficiently small neighbourhood of given ones.
\end{proposition}

\begin{proof}
The linear system $\dot\psi=\mathsf KP$, $\dot P=-V_s''(\psi_*)(\psi-\psi_*)$ is hyperbolic:
the square of its matrix has the diagonal blocks $-\mathsf KV_s''(\psi_*)$ and its
transpose, which have no eigenvalues on $(-\infty,0]$. We apply Theorem~\ref{thm:hyp} and
Remark~\ref{rem:hyp}(2) with $q=1$, the kept pair $(Y,j)$,
$\mathsf h(j)=\frac{\Omega_b}{d}j+\frac12\Omega_b'j^2$, the eliminated pairs
$\zeta=(\psi-\psi_*,P)$, the function
$N=\frac12P\cdot\mathsf KP+V_s(\psi)-V_s(\psi_*)$, and with $G$ multiplied by a cut-off
function of $j$ which is equal to one for $|j|\le\rho$ and vanishes for $|j|\ge2\rho$. The
hypothesis \ref{P1} involves only the derivatives of\/ $\mathsf h$ of orders at least two, so
the constants do not depend on $\Omega_b/d$. The last assertion holds because
Theorem~\ref{thm:hyp} admits a deviation $\epsilon_1$ of the linear part.
\end{proof}

The independence of the constants of $\Omega_b/d$ is essential: the same statement describes
the edge far from the node, where $\Omega_b/d$ is very large, and the passage of the weak
frequency through zero.

\subsection{The field in an edge chart}\label{ss:edge-field}
Let $\Pi$ be a rational plane, let $p_*\in D$ be a point with $g(p_*)\in\Pi\setminus\{0\}$ at
which $\Pi$ is nondegenerate, let $E_*=H(p_*)$, and let $M$ be an integer clock chart adapted
to\/ $\Pi$ near $p_*$ \textup{(}Lemma~\ref{lem:adapted}\textup{)}. We use the notation of
Section~\ref{ss:level-function}, and we denote the angles and the actions of the chart by
\[
 \psi\in\T^l\ \text{(strong)},\qquad y\in\T\ \text{(weak)},\qquad t\ \text{(the clock)};
 \qquad z=(v,u)\in\R^l\times\R ,
\]
so that $v$ and $u$ are the strong actions $I$ and the weak action $J$ of
Section~\ref{ss:edges}. We write $\mathsf h(u,v;E)=h((v,u),E)$ and assume that $\rho_0$ is so
small that $\|\mathsf h_{vv}-\mathsf K_*\|\le\frac12\|\mathsf K_*^{-1}\|^{-1}$ on
$\Ball_*\times\cI_*$, where $\mathsf K_*$ is the value of\/ $\mathsf h_{vv}$ at
$(z_*,E_*)$. Then $\mathsf h_{vv}$ is invertible on $\Ball_*\times\cI_*$, and for fixed $u$
and $E$ the equation $\mathsf h_v(u,v;E)=0$ has at most one solution $v$ with
$(v,u)\in\Ball_*$, by the mean value inequality on the convex set of these $v$, as in the
proof of Lemma~\ref{lem:centre}. The edge set of\/ $\Pi$ on the level $E$ is given by
$\mathsf h_v=0$, so by Lemma~\ref{lem:edge} it is, inside $\Ball_*$, the critical branch
$v=v_h(u;E)$ of\/ $\mathsf h(\cdot\,;E)$, and $\Omega(u;E)$ is its weak frequency: on the
edge the strong angles do not move, and the weak angle makes $\Omega$ turns during one turn
of the clock.

We assume the perturbation in the form
\begin{equation}\label{eq:edge-F}
 F=\lambda\,\bigl(V_0+\vartheta\,V_1+\vartheta\,R_0\bigr),\qquad\lambda>0,\quad0<\vartheta\le1,
 \qquad d=\sqrt{\lambda\,\vartheta},
\end{equation}
on $\T^n\times\mathcal N_*$, where
\begin{enumerate}[label=\textup{(F\arabic*)},leftmargin=*]
\item\label{F1} $V_0$ and $V_1$ are trigonometric polynomials in $\theta$,
$V_i=\sum_{k\in\mathsf S_i}\widehat V_i(k,p)\,e^{2\pi ik\cdot\theta}$, with finite sets
$\mathsf S_i\subset\Z^n$ and coefficients of class $C^{r+4}$ in $p$ with norms at most $C_1$;
\item\label{F2} $R_0$ is a real function with $\|R_0\|_{C^{r+4}}\le\xi\le1$.
\end{enumerate}
The number $\vartheta$ is the relative strength of the two parts of the perturbation, and $d$
is the unit of action which corresponds to the weaker part $V_1$. For a vector $k\in\Z^n$
let $(\kappa_\psi,\kappa_y,\kappa_t)\in\Z^l\times\Z\times\Z$ be its coordinates in the basis
of the rows of $M$, so that
\[
 k\cdot\theta=\kappa_\psi\cdot\psi+\kappa_y\,y+\kappa_t\,t,\qquad
 k\in\Gamma_\Pi\iff\kappa_y=\kappa_t=0 .
\]
At a point of the edge with the weak frequency $\Omega$ the harmonic with the wave vector $k$
rotates with the frequency $\kappa_y\Omega+\kappa_t$. Let $p_b$ be a point of the edge on the
level $E$, with the coordinate $z_b=(v_b,u_b)$ and the weak frequency
$\Omega_b=\Omega(u_b;E)$. The \emph{strong potential} at $p_b$ is
\begin{equation}\label{eq:strong-potential}
 V_s(\psi)=\frac1{\nu(p_b)}\sum_{k\in\Gamma_\Pi\setminus\{0\}}
 \Bigl(\frac{\widehat V_0(k,p_b)}{\vartheta}+\widehat V_1(k,p_b)\Bigr)\,
 e^{2\pi i\kappa_\psi\cdot\psi},
\end{equation}
where $\widehat V_i(k,\cdot)=0$ for $k\notin\mathsf S_i$: it is formed by the harmonics of
the perturbation which are resonant along the whole edge. The other harmonics are measured
by the number
\begin{equation}\label{eq:sigma-b}
 \sigma_b=\max\Bigl(\,\max_{k\in\mathsf S_0\setminus\Gamma_\Pi}
 \frac{1}{\vartheta\,|\kappa_y\Omega_b+\kappa_t|}\,,\
 \max_{k\in\mathsf S_1\setminus\Gamma_\Pi}\frac{1}{|\kappa_y\Omega_b+\kappa_t|}\Bigr),
\end{equation}
which is finite if no vector of\/ $(\mathsf S_0\cup\mathsf S_1)\setminus\Gamma_\Pi$ is
resonant at $p_b$.

\begin{proposition}[field in an edge chart]\label{prop:edge-field}
Let $r\ge0$ and $\rho>0$. There are positive numbers $\lambda_0$ and $C$, depending only on
$r,\rho,C_1$, the sets $\mathsf S_i$ and the chart, with the following property. Let $F$ be
as in \eqref{eq:edge-F}, \ref{F1}, \ref{F2} with $\lambda\le\lambda_0$, let $E\in\cI_*$, and
let $p_b$ be a point of the edge of\/ $\Pi$ on the level $E$ with $|z_b-z_*|\le3\rho_0/4$
and with $d\,\sigma_b\le1$, and let $\psi_*\in\R^l$. Consider the change of variables which
is the composition of the edge chart \eqref{eq:edge-variables} at $u_b$, with this
$\psi_*$, and of a shift of the momenta as in Lemma~\textup{\ref{lem:frozen}}. In the new
variables $(Y,\psi,j,P)$ and the time $s=d\,t$ the reduced system of $H+F$ on the level $E$
is, for $|j|,|P|\le\rho$ and for all $\psi$ in the lift\/ $\R^l$ of the strong angles,
Hamiltonian with respect to $dj\wedge dY+dP\wedge d\psi$ with
\begin{equation}\label{eq:edge-field}
 K=\frac{\Omega_b}{d}\,j+\tfrac12\,\Omega_b'\,j^2+\tfrac12\,P\cdot\mathsf KP+V_s(\psi)+G,\qquad
 \|G\|_{C^r}\le C\Bigl(\xi+d\,\sigma_b+\frac d\vartheta+\frac\lambda\vartheta\Bigr),
\end{equation}
up to an additive constant, where $\Omega_b$, $\Omega_b'$ and $\mathsf K$ are the quantities of
Lemma~\textup{\ref{lem:edge-chart}} for\/ $\mathsf h(\cdot\,;E)$ at $u_b$. The shift of the
momenta is bounded by $C\,d\,\sigma_b$ in $C^{r+1}$. The constants do not depend on
$\psi_*$, and the Hamiltonian $K$ and the shift of the momenta are invariant under the
translations $(Y,\psi)\mapsto(Y+L\cdot m,\psi+m)$, $m\in\Z^l$, where $L=v_h'(u_b;E)$. The
action forms of the old and the new systems are related by \eqref{eq:edge-form} and by the
identity of Lemma~\textup{\ref{lem:frozen}}.
\end{proposition}

\begin{proof}
We take $\lambda_0$ so small that $d\le\sqrt{\lambda_0}$ does not exceed the number $d_1$ of
Lemma~\ref{lem:edge-chart} for a width which is larger than $\rho$ by the bound for the
shift of the momenta obtained below. By Lemma~\ref{lem:level-F} the reduced Hamiltonian is
\[
 h_F=h+\lambda\,\mathsf r_EV_0+\lambda\vartheta\,\mathsf r_E(V_1+R_0)+\varrho_2,\qquad
 \|\varrho_2\|_{C^{r+1}}\le C\lambda^2 .
\]
We pass to the edge chart of Lemma~\ref{lem:edge-chart} at $u_b$ with the unit $d$ and to the
time $s=dt$. By \eqref{eq:edge-form}, as in Lemma~\ref{lem:rescaling}, the system is again
Hamiltonian, and the Hamiltonian is divided by $d^2=\lambda\vartheta$. By
\eqref{eq:edge-kinetic} it becomes, up to a constant,
\[
 \frac{\Omega_b}{d}\,j+\tfrac12\,\Omega_b'\,j^2+\tfrac12\,P\cdot\mathsf KP
 +\frac{\mathsf r_EV_0}{\vartheta}+\mathsf r_EV_1+\mathsf r_ER_0+d\,T
 +\frac{\varrho_2}{\lambda\vartheta},
\]
where the functions are evaluated at the point with $u=u_b+dj$, $v=v_b+d(Lj+P)$. The last
term is bounded by $C\lambda/\vartheta$ and the term $\mathsf r_ER_0$ by $C\xi$, both in
$C^{r+1}$. Replacing this point by $p_b$ in the coefficients of\/
$\mathsf r_EV_0/\vartheta$ and of\/ $\mathsf r_EV_1$ we make an error of order $d/\vartheta$
in $C^{r+1}$, because every derivative with respect to $j$ or $P$ produces a factor $d$.
After the replacement the two terms form a trigonometric polynomial with constant
coefficients,
\[
 \sum_{k\in\mathsf S_0\cup\mathsf S_1}c_k\,
 e^{2\pi i(\kappa_\psi\cdot\psi+\kappa_yy+\kappa_tt)},\qquad
 c_k=\frac1{\nu(p_b)}\Bigl(\frac{\widehat V_0(k,p_b)}{\vartheta}+\widehat V_1(k,p_b)\Bigr),
\]
and $y=Y-L\cdot(\psi-\psi_*)$. The terms with $\kappa_y=\kappa_t=0$ give $V_s(\psi)$ and a
constant. The other terms form a function $D(Y,\psi,t)$ as in Lemma~\ref{lem:frozen}, with
$q=1$, with $\psi$ in the role of the variable $z$ of that lemma, with $\varpi=\Omega_b$,
and with the divisors $\kappa_y\Omega_b+\kappa_t$. By the definition \eqref{eq:sigma-b} the
function $S$ of \eqref{eq:frozen} satisfies $\|\nabla S\|_{C^{r+1}}\le C\,d\,\sigma_b$. The
shift of Lemma~\ref{lem:frozen} removes $D$ exactly. Since $d\sigma_b\le1$, it maps the set
where the new momenta are at most $\rho$ into a bounded set, on which the preceding
estimates hold with other constants; it changes the quadratic terms and the remainders by at
most a constant times $\|\nabla S\|_{C^{r+1}}$ in $C^r$, and it does not change $V_s$, which
does not depend on the momenta. The function $D$ is periodic in $Y$ and in $t$, because
$\kappa_y$ and $\kappa_t$ are integers, so $S$ is periodic in $Y$ and in $t$ as well.
Finally, all the functions which occur in the proof, $S$ and its gradient included, are
functions of the momenta and of the angles $(\psi,y,t)$, periodic in $\psi$, $y$ and $t$,
with $y=Y-L\cdot(\psi-\psi_*)$; the point $\psi_*$ enters the coefficients of $D$ and $S$
only through factors $e^{2\pi i\kappa_yL\cdot\psi_*}$ of modulus one. Hence the estimates
hold for all $\psi\in\R^l$ with constants which do not depend on $\psi_*$, and the
translations $(Y,\psi)\mapsto(Y+L\cdot m,\psi+m)$, which do not change $y$ and change
$\psi$ by an integer vector, leave $K$ and the shift invariant.
\end{proof}

\begin{remark}\label{rem:edge-field}
\begin{enumerate}[label=\textup{(\arabic*)},leftmargin=*]
\item If no nonzero vector of\/ $\mathsf S_0$ belongs to $\Gamma_\Pi$, the strong potential
\eqref{eq:strong-potential} is formed by the harmonics of\/ $V_1$ and does not depend on
$\vartheta$. This is the case for the edges of a route when the nonzero vectors of\/
$\mathsf S_0$ are multiples of old rows. Indeed, if a multiple of an old row $k$ belonged to
$\Gamma_\Pi$, then $k\in\Gamma_\Pi$, because $\Gamma_\Pi$ is saturated, and the whole edge
segment would lie on the old wall $W_k$; this contradicts \ref{R4}, by which an edge segment
of a route meets the old walls in finitely many points.
\item The harmonics which are removed may be large: those of\/ $V_0$ have the size
$1/\vartheta$ in the units of the edge. Nevertheless the error is determined by $d\sigma_b$
only, because these terms do not depend on the momenta.
\item The number $\sigma_b$ is infinite exactly at the points of the edge where some vector
of\/ $(\mathsf S_0\cup\mathsf S_1)\setminus\Gamma_\Pi$ is resonant. A vector with
$\kappa_y=0$ is never resonant on the edge, and a vector with $\kappa_y\ne0$ is resonant
where $\Omega=-\kappa_t/\kappa_y$. On an edge segment of a route the function $\Omega$ is
analytic and not constant, so the segment contains finitely many such points. A node of
the route which lies on the segment is among them if the perturbation contains a harmonic
which is resonant at the node and not along the segment: a harmonic of the old row at an
old-wall node, or a harmonic of the other active row at a free turn. The neighbourhoods of
the nodes are considered in the next subsection and in Sections~\ref{sec:fullnode}
and~\ref{sec:freeturn}.
\item The proposition is used together with Proposition~\ref{prop:edge-graph}: if $V_s$ has
a critical point $\psi_*$ at which $-\mathsf KV_s''(\psi_*)$ has no eigenvalues on
$(-\infty,0]$, and if the right-hand side of \eqref{eq:edge-field}, with $r+6$ in place of
$r$, is at most $\xi_0$, then the strong pairs are eliminated and the weak pair moves
according to \eqref{eq:edge-motion}. The admissible size $\xi_0$ of the error is determined
by $V_s$, $\mathsf K$ and the widths, and does not depend on $\lambda$.
\item \emph{Harmonics which are not removed.} Let\/
$\mathsf S'\subset(\mathsf S_0\cup\mathsf S_1)\setminus\Gamma_\Pi$, and let $\sigma_b'$ be
the number \eqref{eq:sigma-b} with the maxima taken over the vectors which do not belong to\/
$\mathsf S'$. If the shift of the momenta is applied only to the harmonics outside\/
$\mathsf S'$, the proposition holds with $\sigma_b'$ in place of $\sigma_b$ and with the
bound for\/ $\|G\|_{C^r}$ increased by
\begin{equation}\label{eq:edge-kept}
 C\sum_{k\in\mathsf S'}\ \sup\ \sum_{|\beta|\le r+1}d^{|\beta|}\Bigl(
 \frac{|\partial_p^\beta\widehat V_0(k,p)|}{\vartheta}+|\partial_p^\beta\widehat V_1(k,p)|\Bigr),
\end{equation}
where the supremum is taken over the points $p$ of the level $E$ whose coordinates $z$ lie
in the ball of radius $Cd$ around $z_b$. Indeed, in the proof these harmonics are left in
the Hamiltonian with the coefficients which they have at the current point; a derivative
with respect to $j$ or $P$ produces a factor $d$, and the composition with the shift of the
momenta, which is bounded by $Cd\sigma_b'\le C$ in $C^{r+1}$, costs one derivative. This is
used when a harmonic is resonant at the point $p_b$, or close to it, and its coefficient is
small there.
\end{enumerate}
\end{remark}

\subsection{The edge near a node}\label{ss:edge-node}
Let now $p_*$ be, in addition, a rational regular point, and let $M$ be a node chart at
$p_*$ \textup{(}Section~\ref{ss:node-chart}\textup{)} which is adapted to\/ $\Pi$: its first
$l$ rows form a basis of\/ $\Gamma_\Pi$, and its $m$-th row completes it to a basis of\/
$\Gamma_{p_*}$. Such a chart exists, because $\Gamma_\Pi$ is a saturated sublattice of\/
$\Gamma_{p_*}$. In this subsection the actions are measured from the centre $z_E$ of
Lemma~\ref{lem:centre}: we write $z=z_E+(v,u)$ and
\[
 \mathsf h(u,v;E)=h\bigl(z_E+(v,u),E\bigr)-h(z_E,E) .
\]
Then the critical branch passes through the origin, $v_h(0;E)=0$, and the origin is the node
$p_E$ on the level $E$. Since all the frequencies vanish at the node and $p_*$ is a regular
point, after decreasing $\rho_0$ we have for some $u_0>0$ and $b_0>0$
\begin{equation}\label{eq:edge-twist}
 \Omega(0;E)=0,\qquad|\Omega'(u;E)|\ge b_0\qquad(|u|\le u_0,\ E\in\cI_*),
\end{equation}
and
\begin{equation}\label{eq:edge-divisors}
 |\kappa_y\,\Omega(u;E)+\kappa_t|\ge\tfrac12\qquad\text{for }k\in\mathsf S_0\cup\mathsf S_1
 \text{ with }\kappa_t\ne0,\quad|u|\le u_0 .
\end{equation}
The vectors with $\kappa_t=0$ are those which are resonant at the node. Decreasing $u_0$ once
more, we may also assume that the points $z_b=z_E+(v_h(u_b;E),u_b)$ of the edge with
$|u_b|\le u_0$ satisfy $|z_b-z_*|\le3\rho_0/4$; recall that $|z_E-z_*|\le\rho_0/2$.

\begin{corollary}[the edge near a node]\label{cor:edge-node}
In this situation put\/ $\mathfrak d=d/\vartheta$ if there is $k\in\mathsf S_0$ with
$\kappa_t=0$ and $\kappa_y\ne0$, that is, if\/ $V_0$ has a harmonic which is resonant at the
node but not along the edge, and\/ $\mathfrak d=d$ otherwise. Let $M_0\ge1/b_0$,
$d\le\vartheta/2$, and let the point $p_b$ of the edge satisfy
\[
 M_0\,\mathfrak d\le|u_b|\le u_0 .
\]
Then
\[
 d\,\sigma_b\le\max\Bigl(\frac{2d}\vartheta,\,\frac{\mathfrak d}{b_0|u_b|}\Bigr)
 \le\frac{2d}\vartheta+\frac1{b_0M_0},
\]
and the conclusions of Proposition~\textup{\ref{prop:edge-field}} hold with
\[
 \|G\|_{C^r}\le C\Bigl(\xi+\frac1{M_0}+\frac d\vartheta+\frac\lambda\vartheta\Bigr).
\]
\end{corollary}

\begin{proof}
By \eqref{eq:edge-divisors} the divisors with $\kappa_t\ne0$ are at least $\frac12$ in
absolute value. By \eqref{eq:edge-twist} the divisors with $\kappa_t=0$, $\kappa_y\ne0$
satisfy $|\kappa_y\Omega_b|\ge b_0|u_b|$; the corresponding terms of \eqref{eq:sigma-b} are
at most $1/(\vartheta b_0|u_b|)$ if such vectors occur in $\mathsf S_0$, and at most
$1/(b_0|u_b|)$ otherwise. Hence $d\sigma_b\le\max\bigl(2d/\vartheta,\,
\mathfrak d/(b_0|u_b|)\bigr)\le1$.
\end{proof}

Thus the edge chart can be used only at a certain distance from the node
\textup{(}Figure~\ref{fig:edge-near-node}\textup{)}, and there are two
cases. If the old part $V_0$ of the perturbation has no harmonics which are resonant at the
node, as at the free turns, the cut $u_b$ must be at a distance of at least $M_0$ units $d$
from the node. At an old-wall node the harmonics of the old row are resonant at the node,
they are $1/\vartheta$ times larger than the new part in the units of the edge, and the cut
must be at a distance of at least $M_0\,\delta/\sqrt\vartheta$, where $\delta=\sqrt\lambda$
is the unit of action of the node chart of Theorem~\ref{thm:fullnode}. In both cases the
number $M_0$ is determined by the strong potential, as in Remark~\ref{rem:edge-field}(4),
before $\lambda$ is chosen.

\input{figures/fig-edge-near-node}

At a far cut the same solutions are described in the node chart, with the unit $\delta$, and
in an edge chart with the unit $d$. The following lemma compares the coordinates. Let
\[
 \beta(E)=-v_h'(0;E)\in\R^l,\qquad\beta=\beta(E_*).
\]

\begin{lemma}[node units and edge units]\label{lem:node-edge}
Let $\delta>0$ and $E\in\cI_*$, let the weak and the strong actions, measured from the
centre $z_E$, be written as $u=\delta I_w$, $v=\delta I_s$, and let $u_b=\delta I_b$ with
$|u_b|\le u_0$. Then the variables \eqref{eq:edge-variables} of the edge chart at $u_b$ with
the unit $d$ are
\[
 j=\frac\delta d\,(I_w-I_b),\qquad
 P=\frac\delta d\,\bigl(I_s+\beta\,I_w\bigr)+\varrho ,
\]
\[
 |\varrho|\le C\,\frac{\delta}{d}\Bigl(\delta\,|I_b|^2+\bigl(\delta|I_b|+|E-E_*|\bigr)\,
 \bigl(|I_b|+|I_w-I_b|\bigr)\Bigr),
\]
where $C$ depends only on the chart. If $I_w$ and $I_s$ are functions of a parameter, the
derivative of $\varrho$ is bounded by
$C\frac\delta d(\delta|I_b|+|E-E_*|)$ times the derivative of $I_w$.
\end{lemma}

\begin{proof}
By definition $d\,P=v-v_h(u_b)-L\,(u-u_b)$ with $L=v_h'(u_b)$, all at the energy $E$. Since
$v_h(0;E)=0$ and the critical branch is defined for $|u_b|\le u_0$, we have
$v_h(u_b)=-\beta(E)u_b+O(u_b^2)$ and $L=-\beta(E)+O(|u_b|)$, and
$|\beta(E)-\beta|\le C|E-E_*|$. Hence
\[
 d\,P=(v+\beta u)+(\beta(E)-\beta)\,u+O(u_b^2)+O(|u_b|)\,|u-u_b| ,
\]
which gives the formula with $u=\delta I_w$, $v=\delta I_s$; no bound on $u$ and $v$ is
needed, because $dP$ is an affine function of them. In the derivative with respect to a
parameter only the terms containing $u$ contribute, apart from $v+\beta u$.
\end{proof}

The lemma concerns the variables \eqref{eq:edge-variables}, without the shift of the
momenta of Proposition~\ref{prop:edge-field}. When the chart of that proposition is used,
its momenta differ from \eqref{eq:edge-variables} by this shift, which is bounded by
$C\,d\,\sigma_b$ and has to be added to the remainder. If Theorem~\ref{thm:fullnode} is
applied in the node chart of this subsection, then by \eqref{eq:node-variables} the actions
of the lemma are $(I_s,I_w)=J-\delta\,\partial_xU_*(x,t)$ in the variables $J$ of the
theorem; thus these variables enter only after the shift $\delta\,\partial_xU_*$, which is
bounded by $\delta\|\partial_xU_*\|_{C^0}$.

For instance, if\/ $d=\delta\sqrt\vartheta$ and $|I_b|=K_0/\sqrt\vartheta$ with a constant
$K_0$, as at an old wall, then on the sets where $|I_w-I_b|\le|I_b|$
\[
 |\varrho|\le C\Bigl(\frac{\delta K_0^2}{\vartheta^{3/2}}+\frac{|E-E_*|\,K_0}{\vartheta}\Bigr).
\]
Thus, after $\vartheta$ and $K_0$ have been fixed, the edge variables are close to the linear
expressions $(I_w-I_b)/\sqrt\vartheta$ and $(I_s+\beta I_w)/\sqrt\vartheta$ in the node
variables, provided that $\delta$ and the interval of energies are small enough. At the cuts
of the old-wall nodes this is Proposition~\ref{prop:higher-cuts}: there
$K_0=\sqrt\vartheta\,|I_b|\ge M_0+1$ by \eqref{eq:higher-cut-far}, so that the point of the
cut lies in the range $|u_b|\ge M_0\,\mathfrak d$ of Corollary~\ref{cor:edge-node}, and the
node chart is taken with a width which is fixed after the cuts, so that it contains the
cycles of the model up to them \textup{(}Theorem~\ref{thm:prep-higher}\textup{)}.

The vector $\beta$ and the twist at the node are computed from the kinetic part of the model.

\begin{lemma}\label{lem:beta}
\begin{enumerate}[label=\textup{(\alph*)},leftmargin=*]
\item \emph{An old wall.} Let the kinetic part of the model at the node be
$\frac{\mathsf A}2(I+b\cdot J')^2+\frac12J'\cdot\mathsf DJ'$ as in
\eqref{eq:senior-kinetic}, where $I$ is conjugate to the weak angle of the edge and $J'$ to
its strong angles \textup{(}thus here, as in \eqref{eq:senior-kinetic}, the letter $I$
denotes a weak action, and not the strong actions as in Section~\ref{ss:edge-field}\textup{)},
and let $\mathsf D$ be invertible and $1+\mathsf A\,c\ne0$, where
$c=b\cdot\mathsf D^{-1}b$. Then
\[
 \tfrac{\mathsf A}2(I+b\cdot J')^2+\tfrac12J'\cdot\mathsf DJ'
 =\tfrac12\,(J'+\beta I)\cdot(\mathsf D+\mathsf Abb^t)(J'+\beta I)
 +\frac{\mathsf A}{2(1+\mathsf Ac)}\,I^2,\qquad
 \beta=(\mathsf D+\mathsf Abb^t)^{-1}\mathsf Ab .
\]
Consequently $v_h'(0;E_*)=-\beta$, the strong kinetic matrix is
$\mathsf D+\mathsf Abb^t$, and $\Omega'(0;E_*)=\mathsf A/(1+\mathsf Ac)$.
\item \emph{Two pairs.} Let the kinetic part of a model with two pairs of variables be
$\frac A2(I+bJ)^2+\frac D2J^2$, where $I$ and $J$ are conjugate to angles $x$ and $\psi$, let
$C=D+Ab^2\ne0$, and let $y$ be an angle such that $x=Ny+\ell\psi$ with integers $N\ge1$ and
$\ell$. Then the actions conjugate to $(y,\psi)$ are $u=NI$ and $v=J+\ell I$, and
\[
 \tfrac A2(I+bJ)^2+\tfrac D2J^2=\tfrac C2\,(v+\beta'u)^2+\frac{AD}{2CN^2}\,u^2,\qquad
 \beta'=\frac{\beta-\ell}{N},\quad\beta=\frac{Ab}{C}.
\]
Consequently, for the edge with the strong angle $\psi$ and the weak angle $y$,
\[
 v_h'(0;E_*)=-\beta',\qquad\Omega'(0;E_*)=\frac{AD}{CN^2},\qquad
 y-\beta'\psi=\frac{x-\beta\psi}{N}.
\]
\end{enumerate}
\end{lemma}

\begin{proof}
(a) Completing the square in $J'$ gives the first term and the coefficient
$\frac12(\mathsf A-\mathsf A^2\,b\cdot(\mathsf D+\mathsf Abb^t)^{-1}b)$ of $I^2$. The matrix
$\mathsf D+\mathsf Abb^t$ is invertible, because its determinant is
$(1+\mathsf Ac)\det\mathsf D$, and by the Sherman--Morrison formula
$b\cdot(\mathsf D+\mathsf Abb^t)^{-1}b=c/(1+\mathsf Ac)$. The critical branch of the
quadratic form is $J'=-\beta I$, and along it the form is equal to
$\frac{\mathsf A}{2(1+\mathsf Ac)}I^2$.

(b) From $I\,dx+J\,d\psi=NI\,dy+(J+\ell I)\,d\psi$ we get $u$ and $v$. Completing the square
in $J$, $\frac A2(I+bJ)^2+\frac D2J^2=\frac C2(J+\beta I)^2+\frac{AD}{2C}I^2$, and
$J+\beta I=v+\beta'u$.
\end{proof}

In (a) the edge is the one which crosses the old wall, and its weak angle is the angle of
the old row. The node chart of Section~\ref{ss:senior-pair}, in which the old row is the
first one, becomes a chart adapted to the plane of the edge, as in this subsection, after
the first row is moved to the $m$-th place; the statements of (a) refer to the latter
chart. By Lemma~\ref{lem:datum}(c) and Lemma~\ref{lem:node-clock}(a) the strong kinetic
matrix is $q_V\,(VSV^t+Abb^t)$ in the notation of Section~\ref{ss:senior-pair}. In (b)
the angles $x$ and $\psi$ are those of the two active rows at a node, and $N$ is the index
of Lemma~\ref{lem:node-clock}(b). In both cases the model may contain a common factor, as in
Remark~\ref{rem:node-comments}(3); then the twist is multiplied by it.

\section{The free turn}\label{sec:freeturn}

Let $n\ge4$ and let $p_*$ be a free turn of a route on the level $E_*$, between edge segments
with the planes $\Pi$ and $\Pi'$ \textup{(}Definition~\ref{def:route}\textup{)}, which
satisfies the node condition \textup{(}Definition~\ref{def:turn-condition}\textup{)}. At
$p_*$ all the $n-1$ resonant angles are slow, but only two of them, the \emph{active} ones,
are needed to pass from one edge to the other: the $n-3$ \emph{common} strong angles, which
correspond to the lattice $\Gamma_0=\Gamma_\Pi\cap\Gamma_{\Pi'}$, are strong on both edges.
In this section the common pairs are eliminated near a saddle of their own potential, which
is chosen $\varkappa^{-2}$ times stronger than the potential of the active pairs. This leads
to a system with two degrees of freedom, the \emph{active system}, which is studied on a
second, smaller scale. Two estimates are obtained for it: on a bounded set, where it is close
to the model of two active angles, and far from the node along each of the two edges.
Finally we describe the chart of an edge at a fixed distance from the node, in which the
description is again that of Section~\ref{sec:edges}.

\subsection{Setting}\label{ss:turn-setting}
We use a node chart $M$ at $p_*$ \textup{(}Section~\ref{ss:node-chart}\textup{)} whose first
$n-3$ rows form a basis of\/ $\Gamma_0$; it exists because $\Gamma_0$ is saturated in
$\Gamma_{p_*}$. The corresponding angles and the actions, measured from the centre $z_E$ of
Lemma~\ref{lem:centre}, are denoted by
\[
 x\in\T^{n-3},\quad y\in\T^2,\quad t;\qquad z=z_E+(a,v),\quad a\in\R^{n-3},\ v\in\R^2 ,
\]
and we put $\mathsf h(a,v;E)=h(z_E+(a,v),E)-h(z_E,E)$. Thus $\mathsf h$ and its first
derivatives vanish at the origin for every $E\in\cI_*$. The Hessian of\/ $\mathsf h$ at the
origin is nondegenerate, because $p_*$ is a regular point, and so is its block
\[
 \mathsf A_c(E)=\mathsf h_{aa}(0,0;E),
\]
after decreasing $\rho_0$, because by the node condition $\cQ_{p_*}$ is nondegenerate on
$\Gamma_0\otimes\R$. Decreasing $\rho_0$ once more, we may assume that
$\|\mathsf h_{aa}(a,v;E)-\mathsf A_c(E_*)\|\le\frac12\|\mathsf A_c(E_*)^{-1}\|^{-1}$ whenever
$z_E+(a,v)\in\Ball_*$ and $E\in\cI_*$; then for fixed $v$ and $E$ the equation
$\mathsf h_a(a,v;E)=0$ has at most one solution $a$ with $z_E+(a,v)\in\Ball_*$, by the mean
value inequality on the convex set of these $a$, as in the proof of Lemma~\ref{lem:centre}.
Hence, by the implicit function theorem, there is $w_0>0$ such that for $|v|\le w_0$ and
$E\in\cI_*$ the equation
\begin{equation}\label{eq:chi}
 \mathsf h_a(\chi(v),v)=0,\qquad\chi(0)=0,
\end{equation}
has exactly one solution $a=\chi(v)=\chi(v;E)$ with $z_E+(a,v)\in\Ball_*$, and the points
$z_E+(\chi(v),v)$ lie in $\Ball_*$ at a distance of at least $\rho_0/4$ from its boundary;
recall that $|z_E-z_*|\le\rho_0/2$. We put
\begin{equation}\label{eq:hc}
 \mathsf h_c(v)=\mathsf h(\chi(v),v),\qquad\mathsf h_c'(v)=\mathsf h_v(\chi(v),v),\qquad
 \mathsf h_c''(v)=\bigl(\mathsf h_{vv}-\mathsf h_{va}\mathsf h_{aa}^{-1}\mathsf h_{av}\bigr)
 (\chi(v),v) .
\end{equation}
The surface $\{a=\chi(v)\}$ is called the \emph{critical surface}; on it the common angles do
not move. We have $\mathsf h_c(0)=0$, $\mathsf h_c'(0)=0$, and
\[
 \mathsf D_c=\mathsf D_c(E)=\mathsf h_c''(0)
\]
is the Schur complement of\/ $\mathsf A_c$ in the Hessian of\/ $\mathsf h$ at the origin; in
particular it is nondegenerate. The last two of the first $m$ rows of the chart identify
$\Gamma_{p_*}/\Gamma_0$ with $\Z^2$. By Lemma~\ref{lem:level}(c) and the remark after
Lemma~\ref{lem:duality}, if $\kappa,\kappa'\in\Gamma_{p_*}$ have the classes
$e,e'\in\Z^2$, then
\begin{equation}\label{eq:Dc-form}
 e\cdot\mathsf D_c\,e'=\frac{\cQ_{p_E}(\kappa^\perp,\kappa'^\perp)}{\nu(p_E)} ,
\end{equation}
where $\kappa^\perp$ is the component of $\kappa$ in the $\cQ_{p_E}$-orthogonal complement
of\/ $\Gamma_0\otimes\R$, as in Section~\ref{ss:routes-def}. From now on $e$ and $e'$ denote
the classes of the active rows of the two edges; they are primitive vectors of\/ $\Z^2$
\textup{(}Lemma~\ref{lem:node-clock}(b)\textup{)}. Let $\kappa$, $\kappa'$ be the active rows.
By the node condition \eqref{eq:node} their squares $\cQ_{p_*}(\kappa^\perp,\kappa^\perp)$
and $\cQ_{p_*}(\kappa'^\perp,\kappa'^\perp)$, which are the numbers denoted by $A$ and $C$
in \eqref{eq:node} for the corresponding order of the two rows, are different from zero;
hence, by \eqref{eq:Dc-form} and after decreasing $\rho_0$,
\begin{equation}\label{eq:active-squares}
 e\cdot\mathsf D_c\,e\ne0,\qquad e'\cdot\mathsf D_c\,e'\ne0\qquad(E\in\cI_*).
\end{equation}
The dependence on $E$ will not be indicated. We also put
\[
 \mathsf m(a,v)=\frac{\nu(p_*)}{\nu\bigl(z_E+(a,v),E\bigr)},\qquad
 \mathsf m_c(v)=\mathsf m(\chi(v),v),
\]
so that $\mathsf m_c(0)=1+O(|E-E_*|)$.

The functions $\mathsf h$, $\chi$, $\mathsf h_c$, $\mathsf D_c$ and $\mathsf m_c$ are
determined by $H$, the chart $M$ and the energy. When $\rho_0$ and the interval $\cI_*$ are
decreased, as is done several times in this section, these functions are only restricted to
smaller domains; the number $w_0$, and the numbers $w$ and $w_1$ below, may then have to be
decreased as well. This is used in Remark~\ref{rem:turn-order}(1).

The perturbation is assumed in the form
\begin{equation}\label{eq:turn-F}
 F=\lambda\,\bigl(V_0+\vartheta\,V_1+\vartheta\,R_0\bigr),\qquad
 d=\sqrt{\lambda\,\vartheta},\qquad\Delta=\varkappa\,d,
\end{equation}
on $\T^n\times\mathcal N_*$, with $\lambda>0$, $0<\vartheta\le1$, $0<\varkappa\le1$, where,
for an integer $r\ge1$ and $r_1=r+12$:
\begin{enumerate}[label=\textup{(T\arabic*)},leftmargin=*]
\item\label{T1} $V_0=\sum_{k\in\mathsf S_0}\widehat V_0(k,p)\,e^{2\pi ik\cdot\theta}$ with a
finite set $\mathsf S_0\subset\Z^n$, the coefficients are of class $C^{r_1}$ with norms at
most $C_1$, and $k\cdot g(p_*)\ne0$ for $k\in\mathsf S_0\setminus\{0\}$;
\item\label{T2} $V_1=\nu(p_*)\,\bigl(U(x)+\varkappa^2\,W(y)\bigr)$, where $U$ and $W$ are
real trigonometric polynomials on $\T^{n-3}$ and on $\T^2$ with spectra in fixed finite sets
and with coefficients bounded by $C_1$,
\[
 U(0)=0,\qquad\nabla U(0)=0,\qquad
 \text{the eigenvalues of }-\mathsf A_c(E_*)\,U''(0)\text{ are real and positive};
\]
\item\label{T3} $R_0$ is a real function with $\|R_0\|_{C^{r_1}}\le\xi\le1$.
\end{enumerate}
Thus the old part $V_0$ has no harmonics which are resonant at the node; this corresponds to
the fact that a free turn lies on no old wall \textup{(}\ref{R2}\textup{)}. The function $U$
is the potential of the common pairs, with a nondegenerate critical point at the origin, and
$W$ is the potential of the active pairs. The constants denoted by $C$ below depend on the
chart, on $r$, $C_1$, $\mathsf S_0$, the spectra of $U$ and $W$ and on $U''(0)$, but not on
$\lambda$, $\vartheta$, $\varkappa$, $\xi$ and $E$. Let
\[
 g_c(v)=\frac{\widehat V_0(0,p)}{\nu(p)}\quad\text{at the point }p\text{ with }
 z=z_E+(\chi(v),v)\text{ on the level }E
\]
be the mean value of the reduction of\/ $V_0$ on the critical surface.

\subsection{The first scale}\label{ss:turn-first}

\begin{proposition}[first normal form]\label{prop:turn-first}
Let $\rho_1>0$. There are positive numbers $\lambda_0$ and $C$ such that for
$\lambda\le\lambda_0$ and $E\in\cI_*$ the following holds. There is an exact symplectic change
of the variables $(x,y,a,v)$, depending on $t$ periodically and $C\lambda$-close to the
identity in $C^{r+7}$, namely the change of Lemma~\textup{\ref{lem:homological}}, for which
the action forms are related by \eqref{eq:homological-form}, after which the variables
defined on a lift of $x$ by
\begin{equation}\label{eq:turn-variables}
 a=\chi(v)+d\,P,\qquad Y=y+\chi'(v)^tx,\qquad v=d\,J,\qquad s=d\,t
\end{equation}
satisfy
\begin{equation}\label{eq:turn-form}
 a\cdot dx+v\cdot dy=d\,\bigl(P\cdot dx+J\cdot dY\bigr)+d\mathfrak S,\qquad
 \mathfrak S=x\cdot\bigl(\chi(v)-\chi'(v)\,v\bigr),
\end{equation}
and the reduced system of $H+F$ on the level $E$ is, for $|x|,|P|<3\rho_1$ and
$|dJ|\le w_0$, the Hamiltonian system with respect to $dP\wedge dx+dJ\wedge dY$ with
\begin{equation}\label{eq:turn-K}
\begin{aligned}
 K&=\mathsf h_1(J)+N(x,P,J)+\varkappa^2\,\mathsf B(x,Y,J)+R_1,\\
 \mathsf h_1(J)&=\frac{\mathsf h_c(dJ)}{d^2}+\frac{g_c(dJ)-g_c(0)}{\vartheta},\\
 N&=\int_0^1(1-\varsigma)\,P\cdot\mathsf h_{aa}\bigl(\chi(v)+\varsigma dP,v\bigr)P\,d\varsigma
 +\mathsf m_c(v)\,U(x),\\
 \mathsf B&=\mathsf m_c(v)\,W\bigl(Y-\chi'(v)^tx\bigr),
\end{aligned}
\end{equation}
where $v=dJ$, up to an additive constant, and
\begin{equation}\label{eq:turn-R1}
 \|R_1\|_{C^{r+6}}\le C\Bigl(\xi+\frac d\vartheta+\frac{d^2}{\vartheta^2}\Bigr).
\end{equation}
\end{proposition}

Here $\chi'(v)^tx$ is the vector of\/ $\R^2$ with the components
$\sum_j\partial_{v_i}\chi_j(v)\,x_j$, and in the first term on the right of
\eqref{eq:turn-form} the letter $d$ is the unit of action.

\begin{proof}
\emph{Step 1.} By Lemma~\ref{lem:level-F} the reduced Hamiltonian is
\[
 h_F=h+\lambda\,\mathsf r_EV_0+\lambda\vartheta\,\mathsf r_E(V_1+R_0)+\varrho_2,\qquad
 \|\varrho_2\|_{C^{r+10}}\le C\lambda^2 ,
\]
and $\mathsf r_EV_1=\mathsf m\,(U+\varkappa^2W)$, because $V_1$ depends neither on the
actions nor on the clock.

\emph{Step 2.} Let $(\kappa,\kappa_t)\in\Z^m\times\Z$ be the coordinates of a vector
$k\in\mathsf S_0$ in the basis of the rows of $M$. Since all the frequencies of the chart
vanish at $p_*$, we have $k\cdot g(p_*)=\kappa_t\,\nu(p_*)$, so \ref{T1} means that
$\kappa_t\ne0$ for $k\ne0$. Hence
$|\kappa_t+\kappa\cdot\partial_zh|\ge\frac12$ on $\Ball_*\times\cI_*$ after decreasing
$\rho_0$, and Lemma~\ref{lem:homological} applies, with $r+7$ in place of $r$, to the sum
$G$ of the terms of\/ $\mathsf r_EV_0$ with $k\ne0$, with $\mathsf h_0=h(\cdot,E)$ and with
$\mathsf f$ equal to the rest of $h_F-h$, so that $\|\mathsf f\|_{C^{r+8}}\le C\lambda$. The
remaining term
of\/ $\lambda\mathsf r_EV_0$ is $\lambda$ times the function $g=\widehat V_0(0,p)/\nu$ of
the actions. After the change of variables the reduced Hamiltonian is
\[
 h+\lambda\,g+\lambda\vartheta\,\bigl(\mathsf m\,(U+\varkappa^2W)+\mathsf r_ER_0\bigr)+\varrho_3,
 \qquad\|\varrho_3\|_{C^{r+7}}\le C\lambda^2 .
\]

\emph{Step 3.} The identity \eqref{eq:turn-form} is verified by differentiation: since
$dY=dy+\chi'(v)^tdx+(\chi''(v)[dv])^tx$,
\[
 d\,(P\cdot dx+J\cdot dY)=a\cdot dx+v\cdot dy-(\chi-\chi'v)\cdot dx+x\cdot\chi''(v)[dv,v],
\]
and the last two terms are minus the differential of\/ $\mathfrak S$. Hence, as in
Lemma~\ref{lem:rescaling}, in the variables \eqref{eq:turn-variables} the system is
Hamiltonian with the reduced Hamiltonian divided by $d^2=\lambda\vartheta$. We have
\[
 \frac{\mathsf h(\chi(v)+dP,v)}{d^2}=\frac{\mathsf h_c(v)}{d^2}
 +\int_0^1(1-\varsigma)\,P\cdot\mathsf h_{aa}(\chi(v)+\varsigma dP,v)P\,d\varsigma
\]
by \eqref{eq:chi}. In the other terms we replace the point $(\chi(v)+dP,v)$ by
$(\chi(v),v)$ in the coefficients $g$ and $\mathsf m$; since $\lambda/d^2=1/\vartheta$, this
gives the terms $g_c/\vartheta$ and $\mathsf m_c(U+\varkappa^2W)$ of \eqref{eq:turn-K} and
errors of order $d/\vartheta$ and $d$. The term $\mathsf r_ER_0$ is bounded by $C\xi$, and
$\varrho_3/d^2$ by $C\lambda/\vartheta=C\,d^2/\vartheta^2$. In all these estimates the
derivatives with respect to $P$ and $J$ produce factors $d$, and
$W(y)=W(Y-\chi'(v)^tx)$.
\end{proof}

The function $N$ has a zero of the second order at $(x,P)=0$, and its quadratic part at
$v=0$, $E=E_*$ is $\frac12P\cdot\mathsf A_c(E_*)P+\frac12x\cdot U''(0)x$. By \ref{T2} the
corresponding linear system $\dot x=\mathsf A_c(E_*)P$, $\dot P=-U''(0)x$ is hyperbolic. Note
that the factor $\mathsf m_c(v)$ of $U$ is kept exactly: its variation along the strip
$|v|\le w_0$ need not be small compared with $\varkappa^2$.

\begin{proposition}[elimination of the common pairs]\label{prop:turn-graph}
Let $\rho_1=\frac16$. There are positive numbers $\rho_2$, $w\le\min(w_0/2,1)$,
$\varkappa_0$ and $C$ with the following property. Let $0<\alpha\le1$,
$\varkappa\le\varkappa_0$, $E\in\cI_*$ with $|E-E_*|\le w$, and suppose that in
Proposition~\textup{\ref{prop:turn-first}}, for this $\rho_1$,
\begin{equation}\label{eq:turn-tolerance}
 \|R_1\|_{C^{r+6}}\le\alpha\,\varkappa^2,\qquad d\le w^2\vartheta .
\end{equation}
Then:
\begin{enumerate}[label=\textup{(\alph*)},leftmargin=*]
\item every solution of the system of Proposition~\textup{\ref{prop:turn-first}} which
satisfies $|x|+|P|\le\rho_2$ and $|dJ|\le w$ for all times lies on an invariant graph
$(x,P)=\mathsf Z(s,Y,J)$, with $\|\mathsf Z\|_{C^{r+2}}\le C\varkappa^2$;
\item in coordinates $(\hat Y,\hat J)$ on the graph, which differ from $(Y,J)$ by at most
$C\varkappa^4$ in $C^{r+1}$, the restricted system is, for $|d\hat J|\le w/2$, Hamiltonian
with respect to $d\hat J\wedge d\hat Y$ with
\begin{equation}\label{eq:turn-restricted}
 \widehat K=\mathsf h_1(\hat J)+\varkappa^2\,\mathsf m_c(d\hat J)\,W(\hat Y)+\widehat R,\qquad
 \|\widehat R\|_{C^{r+1}}\le C\,(\alpha+\varkappa^2)\,\varkappa^2 .
\end{equation}
\end{enumerate}
\end{proposition}

\begin{proof}
We apply Theorem~\ref{thm:hyp} with two kept pairs $(Y,J)$, the eliminated pairs
$\zeta=(x,P)$, the operator of the linear system $\dot x=\mathsf A_c(E_*)P$,
$\dot P=-U''(0)x$ in the role of the hyperbolic operator, and with the bound
$\epsilon_2=C\varkappa^2$ in \ref{P3}. The functions in \eqref{eq:turn-K} are defined only
for $|dJ|\le w_0$, and we extend them as in Remark~\ref{rem:hyp}(2). Let $\varphi$ be a smooth
function on $[0,\infty)$ with values in $[0,1]$, equal to one on $[0,1]$ and to zero on
$[2,\infty)$. In $N$ and $\mathsf B$ we replace $v=dJ$ by $\varphi(|dJ|/w)\,dJ$, we multiply
$R_1$ by $\varphi(|dJ|/w)$, and we replace $\mathsf h_1$ by
\[
 \tfrac12\,J\cdot\mathsf D_cJ
 +\varphi(|dJ|/w)\,\bigl(\mathsf h_1(J)-\tfrac12\,J\cdot\mathsf D_cJ\bigr).
\]
Nothing is changed for $|dJ|\le w$. The second inequality in \eqref{eq:turn-tolerance}
implies $d\le w$ and $d^2\le w^2\vartheta$, because $w\le1$ and $\vartheta\le1$. Since
$d\le w$, the derivatives of the function $\varphi(|dJ|/w)$ with respect to $J$ are bounded,
and so are those of the vector $\varphi(|dJ|/w)\,dJ$, whose length is at most $2w$. The
extended $N$ keeps its zero of the second order, and its linearization at $(x,P)=0$ differs
from the hyperbolic operator by at most $Cw$, because the argument $v$ is bounded by $2w$
and $|E-E_*|\le w$. The extended function $\varkappa^2\mathsf B+R_1$ is bounded by
$C\varkappa^2$ in $C^{r+6}$ by \eqref{eq:turn-tolerance}.

It remains to check \ref{P1}. For $|v|\le2w$ the function
$f(v)=\mathsf h_c(v)-\frac12v\cdot\mathsf D_cv$ satisfies $|\partial^if|\le Cw^{3-i}$ for
$i\le3$, because $f$ vanishes at the origin together with its derivatives of the first two
orders. Hence the derivatives of order $i$ of $d^{-2}f(dJ)$ are bounded by
$C\,w\,(w/d)^{2-i}$ for $i\le2$ and by $Cd^{i-2}$ for $i\ge3$, while each derivative of
$\varphi(|dJ|/w)$ gives a factor $d/w$. Thus the second derivatives of the product are
bounded by $Cw$ and the higher ones by $C$. Similarly, the function
$(g_c(dJ)-g_c(0))/\vartheta$ is bounded by $Cw/\vartheta$ on the support of the cut-off and
its derivative of order $i\ge1$ by $Cd^i/\vartheta$, so the derivatives of order $i\ge2$ of
its product with the cut-off are bounded by $C\,d^2/(w\vartheta)\le Cw$. Therefore \ref{P1}
holds with a constant $C_0$ which does not depend on $d$, $\vartheta$ and $w$, although the
function $\mathsf h_1$ itself and its first derivative are large. The same is true for the
bounds of the extended function $N$ in \ref{P2}.

Thus, with $\rho_1=\frac16$, the radius of Theorem~\ref{thm:hyp}, which we denote here by
$\rho_{\mathrm h}$ to distinguish it from the widths below, and the numbers $\epsilon_1^0$,
$\epsilon_2^0$ of that theorem do not depend on $w$. We take for $\rho_2$ a number such that
$|x|+|P|\le\rho_2$ implies $|\zeta|\le\rho_{\mathrm h}$, then $w$ so small that
$Cw\le\epsilon_1^0$, and $\varkappa_0$ so small that $C\varkappa_0^2\le\epsilon_2^0$.
Theorem~\ref{thm:hyp} gives (a) and (b), with $\widehat R$ equal to the sum of
$R_1|_{x=0,P=0}$ and of the error term of \eqref{eq:hyp-restricted}, which is bounded by
$C\varkappa^4$ in $C^{r+1}$; note that $\mathsf B=\mathsf m_c(dJ)W(Y)$ at $x=0$.
\end{proof}

The value $\rho_1=\frac16$ makes the first chart injective. The change of
Lemma~\ref{lem:homological} is injective for every $t$, and a point of the level is
determined by its angles and its actions $z$ in the chart $M$. Hence two points of the
domain $|x|,|P|<3\rho_1$ of the variables \eqref{eq:turn-variables} which have the same
image in the phase space have the same $a$, $v$ and $y$, and angles $x$, $x'$ which differ
by an integer vector. Since $|x-x'|<6\rho_1=1$, this vector is zero, and then the two points
coincide by \eqref{eq:turn-variables}. Thus the first chart of the restricted chart of a free
turn \textup{(}Section~\ref{ss:ring-restricted}\textup{)} is injective on the set
$|\zeta|<3\rho_1$, as that section requires.

The tolerance \eqref{eq:turn-tolerance} fixes the order of the choices. By
\eqref{eq:turn-R1} it holds if
\[
 C\,\xi\le\tfrac13\,\alpha\,\varkappa^2\qquad\text{and}\qquad
 C\Bigl(\frac d\vartheta+\frac{d^2}{\vartheta^2}\Bigr)\le\tfrac23\,\alpha\,\varkappa^2,
 \qquad\frac d\vartheta\le w^2 .
\]
The first inequality is a requirement on the accuracy $\xi$ with which the perturbation is
represented by $V_0+\vartheta V_1$; it involves $\varkappa$ and $\alpha$, but not
$\vartheta$ and $\lambda$. Thus $\varkappa$ and $\alpha$ are chosen first, then the
accuracy $\xi$, then $\vartheta$, and the other inequalities are achieved at the end by
decreasing $\lambda$, because $d/\vartheta=\sqrt{\lambda/\vartheta}$.

\subsection{The active system}\label{ss:turn-active}
On the graph we pass to the second scale: by Lemma~\ref{lem:rescaling}, applied with both
constants equal to $\varkappa$, in the variables
\begin{equation}\label{eq:turn-second}
 \hat J=\varkappa\,j,\qquad s'=\varkappa\,s=\Delta\,t
\end{equation}
the restricted system is Hamiltonian with respect to $dj\wedge d\hat Y$ with the Hamiltonian
$\mathcal K=\widehat K/\varkappa^2$, of period $\Delta$ in $s'$. The corresponding unit of
the actions $v$ is $\Delta=\varkappa d$.

\begin{proposition}[the active system]\label{prop:turn-active}
In the situation of Proposition~\textup{\ref{prop:turn-graph}}, for $|\Delta j|\le w/2$
\begin{equation}\label{eq:turn-active}
 \mathcal K=\frac{\mathsf h_c(\Delta j)}{\Delta^2}
 +\frac{g_c(\Delta j)-g_c(0)}{\vartheta\,\varkappa^2}+\mathsf m_c(\Delta j)\,W(\hat Y)+R_2,
 \qquad\|R_2\|_{C^{r+1}}\le C(\alpha+\varkappa^2).
\end{equation}
Moreover, for every $\rho>0$ there is $C_\rho$ such that, if\/ $\Delta\rho\le w/6$:
\begin{enumerate}[label=\textup{(\alph*)},leftmargin=*]
\item \emph{Bounded part.} For $|j|\le\rho$, up to an additive constant,
\begin{equation}\label{eq:turn-bounded}
 \bigl\|\mathcal K-\mathcal K_*\bigr\|_{C^{r+1}}\le C(\alpha+\varkappa^2)
 +C_\rho\Bigl(|E-E_*|+\Delta+\frac{d}{\vartheta\,\varkappa}\Bigr),\qquad
 \mathcal K_*=\tfrac12\,j\cdot\mathsf D_c(E_*)\,j+W(\hat Y).
\end{equation}
\item \emph{Long part.} Let $|v_\bullet|\le w/3$ and $j=v_\bullet/\Delta+\mathsf p$. For
$|\mathsf p|\le\rho$, up to an additive constant,
\begin{equation}\label{eq:turn-long}
\begin{gathered}
 \mathcal K=\frac{\mathsf h_c'(v_\bullet)\cdot\mathsf p}{\Delta}
 +\tfrac12\,\mathsf p\cdot\mathsf h_c''(v_\bullet)\,\mathsf p+\mathsf m_c(v_\bullet)\,W(\hat Y)
 +R_3,\\
 \|R_3\|_{C^{r+1}}\le C(\alpha+\varkappa^2)
 +C_\rho\Bigl(\Delta+\frac{d}{\vartheta\,\varkappa}\Bigr).
\end{gathered}
\end{equation}
\end{enumerate}
\end{proposition}

\begin{proof}
The formula \eqref{eq:turn-active} is \eqref{eq:turn-restricted} divided by $\varkappa^2$,
with $d\hat J=\Delta j$; the derivatives with respect to $j$ produce factors
$\varkappa\le1$. For (a) we use $\mathsf h_c(0)=0$, $\mathsf h_c'(0)=0$, so that
$\Delta^{-2}\mathsf h_c(\Delta j)=\frac12j\cdot\mathsf D_c(E)j+O(\Delta)$, and
$\|\mathsf D_c(E)-\mathsf D_c(E_*)\|\le C|E-E_*|$, $|\mathsf m_c(\Delta j)-1|\le
C(\Delta\rho+|E-E_*|)$. The second term of \eqref{eq:turn-active} is bounded with its
derivatives by $C\rho\,\Delta/(\vartheta\varkappa^2)=C\rho\,d/(\vartheta\varkappa)$. For
(b) we expand the same terms at $v_\bullet$ instead of the origin; the constants
$\Delta^{-2}\mathsf h_c(v_\bullet)$ and
$(g_c(v_\bullet)-g_c(0))/(\vartheta\varkappa^2)$ are dropped.
\end{proof}

The bounded part \textup{(}Figure~\ref{fig:free-turn}\textup{)} is the place where the active system is compared with the model of two
active angles of Part~IV. By \eqref{eq:Dc-form}, the numbers denoted by $A$, $Ab$ and $C$ in
the node condition \eqref{eq:node}, for the corresponding order of the active rows, are equal to
$\nu(p_*)$ times the numbers $e\cdot\mathsf D_ce$, $e\cdot\mathsf D_ce'$,
$e'\cdot\mathsf D_ce'$ at $E=E_*$; and the errors in \eqref{eq:turn-bounded} can be made
smaller than any given tolerance by choosing first $\varkappa$ and $\alpha$ and then the
interval of energies and $\lambda$. In the long part
the exact linear term at the current energy is kept; therefore no term of order
$|E-E_*|/\Delta$ appears, for the same reason as in Remark~\ref{rem:frozen-centre}. If the
classes $e,e'$ of the two active rows span a sublattice of\/ $\Z^2$ whose index
$[\Z^2:\Z e+\Z e']$ is larger than one \textup{(}Lemma~\ref{lem:node-clock}(b)\textup{)}, the
model is written in the angles $e\cdot y$ and $e'\cdot y$, and the torus of the angles $y$
is a covering of the torus of the model with this number of sheets.

\input{figures/fig-free-turn}

\subsection{The ends of the active system}\label{ss:turn-ends}
Far from the node along the edge of\/ $\Pi$ only the harmonics of $W$ which are multiples of
$e$ remain resonant. Let $W(y)=\sum_{k\in\mathsf S_W}W_k\,e^{2\pi ik\cdot y}$ and let
\[
 W_e(\psi)=\sum_{\ell\in\Z,\ \ell e\in\mathsf S_W}W_{\ell e}\,e^{2\pi i\ell\psi},\qquad\psi=e\cdot y ,
\]
be the part of $W$ with the wave vectors proportional to $e$. In the active system the edge
of\/ $\Pi$ is the curve
\begin{equation}\label{eq:turn-end-line}
 e\cdot\mathsf h_c'(v)=0 ,
\end{equation}
on which the angle $e\cdot y$ does not move. It passes through the origin and is smooth
near it, because $\mathsf D_c$ is nondegenerate.

\begin{lemma}[the ends]\label{lem:turn-ends}
Let $0<c\le\frac12\min_{E\in\cI_*}\|\mathsf D_c(E)^{-1}\|^{-1}$, let $c_0=c/|e|$, and let
$w_1\le w/3$ be so small that $|\mathsf h_c'(v)|\ge c\,|v|$ for $|v|\le w_1$ and
$E\in\cI_*$. Then for every point $v_\bullet$ of the curve \eqref{eq:turn-end-line} with
$|v_\bullet|\le w_1$ and every $k\in\Z^2$ not proportional to $e$
\begin{equation}\label{eq:turn-end-divisor}
 |k\cdot\mathsf h_c'(v_\bullet)|\ge c_0\,|v_\bullet| .
\end{equation}
Consequently, for every $\rho>0$ there are $C_\rho$ and $M_\rho$ with the following
property; they and the constant $C$ below depend only on $r$, $\rho$, $c_0$, a bound for
$\|W\|_{C^{r+6}}$ and upper bounds for $|\mathsf m_c|$ and $\|\mathsf h_c''\|$ on the set
$|v|\le w_1$, and $C$ does not depend on $\rho$. Let $|v_\bullet|\ge M_0\Delta$ with
$M_0\ge M_\rho$, and let Proposition~\textup{\ref{prop:turn-active}(b)} hold for the width
$2\rho$. Then a shift of the momenta $\mathsf p=\mathsf p_1+\partial_YS$ as in
Lemma~\textup{\ref{lem:frozen}}, with
$\|\nabla S\|_{C^{r+2}}\le C\Delta/|v_\bullet|\le C/M_0\le\rho$, transforms
\eqref{eq:turn-long} into the Hamiltonian which for $|\mathsf p_1|\le\rho$ is equal to
\[
 \frac{\mathsf h_c'(v_\bullet)\cdot\mathsf p_1}{\Delta}
 +\tfrac12\,\mathsf p_1\cdot\mathsf h_c''(v_\bullet)\,\mathsf p_1
 +\mathsf m_c(v_\bullet)\,W_e(e\cdot\hat Y)+R_4,\qquad
 \|R_4\|_{C^{r+1}}\le C_\rho\Bigl(\|R_3\|_{C^{r+1}}+\frac1{M_0}\Bigr).
\]
\end{lemma}

\begin{proof}
Such numbers $w_1$ exist, because $\mathsf h_c'(v)=\mathsf D_cv+O(|v|^2)$ and
$|\mathsf D_cv|\ge2c|v|$. On the curve \eqref{eq:turn-end-line} the vector
$\mathsf h_c'(v_\bullet)$ is orthogonal to $e$, so it is equal to $c_\bullet\,e^\perp$, where
$e^\perp=(-e_2,e_1)$ and $|c_\bullet|\,|e|=|\mathsf h_c'(v_\bullet)|\ge c|v_\bullet|$. If
$k$ is not proportional to $e$, the integer $k\cdot e^\perp$ is different from zero, so
$|k\cdot\mathsf h_c'(v_\bullet)|\ge|c_\bullet|\ge c_0|v_\bullet|$, which is
\eqref{eq:turn-end-divisor}. We apply Lemma~\ref{lem:frozen} to the two pairs
$(\hat Y,\mathsf p)$, without the variables $z$, with the time $s'$, the unit $\Delta$ in
place of $d$, $\varpi=\mathsf h_c'(v_\bullet)$ and
$D=\mathsf m_c(v_\bullet)(W-W_e)$, which does not depend on the time. By
\eqref{eq:turn-end-divisor} the coefficient of $e^{2\pi ik\cdot\hat Y}$ in the gradient of
the function \eqref{eq:frozen} is at most $\Delta\,|\mathsf m_c(v_\bullet)|\,|k|\,|W_k|/
(c_0|v_\bullet|)$ in absolute value, and
$|W_k|\le\|W\|_{C^{r+6}}\,(2\pi\max_i|k_i|)^{-r-6}$ for $k\ne0$; hence the gradient is
bounded in $C^{r+2}$ by $C\Delta/|v_\bullet|\le C/M_0$. The shift maps
the set $|\mathsf p_1|\le\rho$ into $|\mathsf p|\le2\rho$, it changes the quadratic term by
at most $C_\rho/M_0$ in $C^{r+1}$, and the composition with it does not increase the norm
of $R_3$ by more than a factor which depends only on $r$ and $\rho$.
\end{proof}

The number $c_0$ does not depend on $w_1$. The condition on $w_1$ holds for every smaller
$w_1$, a number $c$ which is admissible for an interval of energies is admissible for every
smaller interval, and the bounds for $|\mathsf m_c|$ and $\|\mathsf h_c''\|$ remain valid
when $w_1$ is decreased. Hence $c_0$, $C_\rho$ and $M_\rho$ can be fixed with a preliminary
value of $w_1$, and they remain valid when $w_1$, the radius $\rho_0$ of the chart and the
interval $\cI_*$ are decreased \textup{(}Remark~\ref{rem:turn-order}(1)\textup{)}.

After the shift of Lemma~\ref{lem:turn-ends} the system is, up to small errors, the product
of a system with one degree of freedom in the strong pair of the edge and a free motion of
the remaining pair. More precisely, let $e_w\in\Z^2$ complete $e$ to a basis of\/ $\Z^2$,
let $\psi=e\cdot y$ and
$y_w=e_w\cdot y$ be the strong and the weak angle, and let $v_\psi$ and $u$ be the conjugate
actions, so that $v=v_\psi\,e+u\,e_w$. As a function of $(u,v_\psi)$ the function
$\mathsf h_c$ has the critical branch \eqref{eq:turn-end-line} and the strong matrix
$e\cdot\mathsf h_c''e$, which is different from zero for $|v|\le w_1$ after decreasing
$w_1$, by \eqref{eq:active-squares}. Thus Lemma~\ref{lem:edge-chart} applies to it with one
strong pair and the unit $\Delta$: in the corresponding edge chart at $v_\bullet$ the first
two terms of the Hamiltonian of Lemma~\ref{lem:turn-ends} take the form
\eqref{eq:edge-kinetic} without remainder.
Therefore, if $r\ge6$, Proposition~\ref{prop:edge-graph} applies at the ends of the active
system, with $r-5$ in place of $r$ and with the strong potential
$\mathsf m_c(v_\bullet)W_e$, provided that $W_e$ has a critical point $\psi_e$ with
\[
 \bigl(e\cdot\mathsf h_c''(v_\bullet)\,e\bigr)\,W_e''(\psi_e)<0
\]
and that $\alpha$, $\varkappa$, $1/M_0$, $\Delta$ and $d/(\vartheta\varkappa)$ are small
enough. Since $e\cdot\mathsf h_c''e$ does not vanish for $|v|\le w_1$, this inequality holds
for all these $v_\bullet$ if it holds at the node, and then its left-hand side is bounded
away from zero; so the constants of Proposition~\ref{prop:edge-graph} can be taken the same
for all $v_\bullet$ with $|v_\bullet|\le w_1$, by the last assertion of that proposition and
by compactness, and they remain valid when $w_1$ is decreased. On the edge of\/ $\Pi'$ the
same holds with $e'$ in place of $e$.

\subsection{The edge at a fixed distance from the node}\label{ss:turn-outer}
At a fixed positive distance from the node the edge of\/ $\Pi$ is described by an edge chart
in the unit $d$, in which all the $n-2$ strong pairs of the edge are eliminated at once. We
use the node chart adapted to\/ $\Pi$ \textup{(}Section~\ref{ss:edge-node}\textup{)} which
is obtained from the chart of Section~\ref{ss:turn-setting} by the change
$(\psi,y_w)=(e\cdot y,e_w\cdot y)$ of the active angles. Its strong angles are $(x,\psi)$,
with the conjugate actions $(a,v_\psi)$, and its weak angle is $y_w$, with the action $u$.
The two descriptions of the edge are related as follows.

\begin{lemma}[one critical branch]\label{lem:outer-branch}
The critical branch of\/ $\mathsf h$ for the strong actions $(a,v_\psi)$ is the curve
\[
 a=\chi(v),\qquad e\cdot\mathsf h_c'(v)=0 ,
\]
that is, the lift to the critical surface of the curve \eqref{eq:turn-end-line}. The weak
frequency of the edge is $\Omega=e_w\cdot\mathsf h_c'(v)$ along this curve, and the Schur
complement of\/ $\mathsf h_{aa}$ in the strong kinetic matrix
\[
 \mathsf K=\begin{pmatrix}\mathsf h_{aa}&\mathsf h_{av_\psi}\\
 \mathsf h_{v_\psi a}&\mathsf h_{v_\psi v_\psi}\end{pmatrix}
 \qquad\text{is}\qquad e\cdot\mathsf h_c''(v)\,e .
\]
\end{lemma}

\begin{proof}
The equations of the critical branch are $\mathsf h_a=0$, which gives $a=\chi(v)$, and
$\partial_{v_\psi}\mathsf h=0$. On the critical surface the derivatives of\/ $\mathsf h$
and of\/ $\mathsf h_c$ with respect to $v$ coincide, by \eqref{eq:hc}, and
$\partial_{v_\psi}=e\cdot\partial_v$, $\partial_u=e_w\cdot\partial_v$, because
$v=v_\psi e+ue_w$. The last assertion is the formula \eqref{eq:hc} for the second
derivative of\/ $\mathsf h_c$, restricted to the direction $e$.
\end{proof}

Thus the weak frequency and the twist of the edge are the same in the chart of the edge and
in the active system. The harmonics of $V_1$ which are resonant along the edge are those of
$U$ and those of $W$ which are multiples of $e$; the old part $V_0$ has no harmonics which
are resonant at the node. Hence the strong potential \eqref{eq:strong-potential} at a point
$p_b$ of the edge is, up to a constant,
\begin{equation}\label{eq:outer-potential}
 V_s(x,\psi)=\mathsf m(p_b)\,\bigl(U(x)+\varkappa^2\,W_e(\psi)\bigr),
\end{equation}
and Corollary~\ref{cor:edge-node} applies with\/ $\mathfrak d=d$: at a point with
$|u_b|=u_\bullet>0$ fixed, the error in \eqref{eq:edge-field} is bounded by
\[
 C\Bigl(\xi+\frac{d}{u_\bullet}+\frac d\vartheta+\frac{d^2}{\vartheta^2}\Bigr).
\]
In particular, in this chart all the harmonics of $W$ which are not multiples of $e$ are
removed, including those of the other active row. The saddle of the strong potential has
one small exponent.

\begin{lemma}[the outer saddle]\label{lem:outer-saddle}
Let $\psi_e$ be a critical point of $W_e$ and let\/ $\mathsf K$, $V_s$ be as above, at a
point $p_b$ of the edge with $|v|\le w_1$. Suppose that
\[
 \bigl(e\cdot\mathsf h_c''(v)\,e\bigr)\,W_e''(\psi_e)<0 .
\]
After decreasing $w_1$ and the interval of energies, there is $\varkappa_1>0$, depending
only on the constants of this section and on a lower bound for the absolute value of the
left-hand side, such that for $\varkappa\le\varkappa_1$ the matrix
$-\mathsf K\,V_s''(0,\psi_e)$ has no
eigenvalues on $(-\infty,0]$: it has $n-3$ eigenvalues close to those of\/
$-\mathsf A_c(E_*)\,U''(0)$ and one eigenvalue
\[
 -\varkappa^2\,\mathsf m(p_b)\,\bigl(e\cdot\mathsf h_c''(v)\,e\bigr)\,W_e''(\psi_e)\,
 \bigl(1+O(\varkappa^2)\bigr)>0 .
\]
\end{lemma}

\begin{proof}
With $\mathsf m=\mathsf m(p_b)$ the matrix is
\[
 -\mathsf m\begin{pmatrix}\mathsf h_{aa}U''(0)&\varkappa^2\,\mathsf h_{av_\psi}W_e''\\
 \mathsf h_{v_\psi a}U''(0)&\varkappa^2\,\mathsf h_{v_\psi v_\psi}W_e''\end{pmatrix}.
\]
For $\varkappa=0$ its eigenvalues are those of\/ $-\mathsf m\,\mathsf h_{aa}U''(0)$, which
are close to the positive eigenvalues of \ref{T2} when $w_1$ and $|E-E_*|$ are small, and a
simple eigenvalue $0$. For small $\varkappa$ the latter becomes a simple real eigenvalue
which depends analytically on $\varkappa^2$, and the product of all the eigenvalues is
\[
 \det\mathsf K\cdot\det(-V_s'')
 =\det(\mathsf h_{aa})\,\bigl(e\cdot\mathsf h_c''e\bigr)\cdot
 \det\bigl(-\mathsf mU''(0)\bigr)\cdot\bigl(-\mathsf m\varkappa^2W_e''\bigr)
\]
by Lemma~\ref{lem:outer-branch}. The product of the other eigenvalues is
\[
 \det\bigl(-\mathsf m\,\mathsf h_{aa}U''(0)\bigr)\,\bigl(1+O(\varkappa^2)\bigr),
\]
and dividing by it we obtain the formula.
\end{proof}

By Proposition~\ref{prop:edge-graph} the edge chart at the distance $u_\bullet$ from the node
has an invariant graph over the weak pair, with constants which depend on $\varkappa$
through the small exponent of the saddle; these constants are known before $\vartheta$ and
$\lambda$ are chosen. The comparison of the solutions on this graph with those of the active
system on the graph of Proposition~\ref{prop:turn-graph} uses the uniqueness in
Theorem~\ref{thm:hyp}(a) and is carried out in Part~VI.

\begin{remark}[order of the choices]\label{rem:turn-order}
The parameters of this section are chosen in the following order, each of them depending
only on the preceding ones and on the data listed after \ref{T3}.
\begin{enumerate}[label=\textup{(\arabic*)},leftmargin=*]
\item \emph{The chart and the numbers attached to it.} First a \emph{preliminary chart}:
the chart $M$ with a radius $\rho_0^{(0)}$ for which the conditions of
Section~\ref{ss:turn-setting} hold, and a number $w_1^{(0)}>0$ such that $\chi$,
$\mathsf h_c$ and $\mathsf m_c$ are defined for $|v|\le w_1^{(0)}$ and that the conditions
imposed on $w_1$ in Section~\ref{ss:turn-ends}, except $w_1\le w/3$, hold with $w_1^{(0)}$ in
place of $w_1$; they concern only $\mathsf D_c$ and $\mathsf h_c$. With it: the number $c_0$ of
Lemma~\ref{lem:turn-ends}; the width $\rho$ with which this lemma is applied, and the
numbers $C_\rho$, $M_\rho$; the constants of Proposition~\ref{prop:edge-graph} at the ends
of the active system, taken the same for all $|v_\bullet|\le w_1^{(0)}$; the tolerances for
the errors in \eqref{eq:turn-bounded}, \eqref{eq:turn-long} and in
Lemma~\ref{lem:turn-ends}, which are dictated by the model of two active angles; and
$M_0\ge M_\rho$ \textup{(}in Parts~V and~VI this number is denoted by
$M_0^{\mathrm{in}}$\textup{)}. The number $M_0$ and the constants of
Lemma~\ref{lem:turn-ends} depend on the potential $W$ only through a bound for
$\|W\|_{C^{r+6}}$ and through its parts $W_e$, $W_{e'}$ which are resonant along the two
edges. The width of the bounded part \eqref{eq:turn-bounded} enters only the term with
$C_\rho$ in \eqref{eq:turn-bounded} and the condition $\Delta\rho\le w/6$ of
Proposition~\ref{prop:turn-active}, which are conditions of the last step \textup{(6)}; so
it may be chosen at any time before \textup{(6)}. Then the radius
$\rho_0\le\rho_0^{(0)}$ of the chart, which may be taken arbitrarily
small after the preceding numbers, and, depending on it, the numbers $w_0$, $w$,
$w_1\le w_1^{(0)}$, $u_0$, $b_0$ and the constants $C$. A decrease of $\rho_0$ restricts the
functions $\mathsf h$, $\chi$, $\mathsf h_c$, $\mathsf D_c$ and $\mathsf m_c$ to smaller
domains and does not change them \textup{(}Section~\ref{ss:turn-setting}\textup{)}; hence
the numbers fixed with the preliminary chart remain valid, by the paragraph after
Lemma~\ref{lem:turn-ends} and the last paragraph of Section~\ref{ss:turn-ends}. In Part~V
the radius $\rho_0$ is fixed after the radius $\rho_{\mathrm n}$ of the step~\ref{IV4} of
Theorem~\ref{thm:prep-higher}, so that the chart lies in the ball of radius
$\rho_{\mathrm n}$ around the turn.
\item The numbers $\varkappa$ and $\alpha$, such that $\varkappa\le\varkappa_0$,
$\varkappa\le\varkappa_1$ and $C(\alpha+\varkappa^2)$ is within the tolerances; in Part~VI
one more upper bound for $\varkappa$ of the same kind is imposed
\textup{(}Proposition~\ref{prop:nodes-turn}\textup{)}.
\item The distance $u_\bullet\le u_0$ of the outer cut, so small that the corresponding
points of the two edges satisfy $|v|\le w_1$; then the admissible error $\xi_0$ of
Proposition~\ref{prop:edge-graph} for the outer charts, which depends on $\varkappa$, and
in Part~VI the thresholds for the outer stations, which also depend on $\varkappa$.
\item The accuracy $\xi$, such that $C\xi\le\frac13\alpha\varkappa^2$ and
$C\xi\le\xi_0/2$.
\item The relative strength $\vartheta$.
\item The interval of energies, with $|E-E_*|\le w$, and $\lambda$, so small that
$\lambda$ is below the thresholds $\lambda_0$ of Propositions~\ref{prop:turn-first}
and~\ref{prop:edge-field}, that
\[
 d\le w^2\vartheta,\qquad d\le\vartheta/2,\qquad d\le b_0\,u_\bullet,\qquad
 M_0\,\Delta\le w_1,\qquad2\Delta\rho\le w/6
\]
for the widths $\rho$ of \textup{(1)}, and that the terms containing $|E-E_*|$,
$d/\vartheta$, $\Delta$, $d/(\vartheta\varkappa)$ and $d/u_\bullet$ are within the
tolerances. All these conditions hold if\/ $|E-E_*|$ and $d/\vartheta=\sqrt{\lambda/\vartheta}$
are small enough.
\end{enumerate}
In particular, $\vartheta$ may be arbitrarily small compared with $\varkappa$ and $\xi$, and
no lower bound for $\lambda$ in terms of the other parameters is needed.
\end{remark}

\part{Model systems}\label{part:models}

\section{Maps close to the identity}\label{sec:smallstep}

In this part we study two autonomous Hamiltonian systems of mechanical type, the
\emph{models} of the nodes of a route. The first of them has two pairs of conjugate
variables; it is the model at a free turn, after the elimination of the common pairs
\textup{(}Section~\ref{sec:freeturn}\textup{)}, and at all the nodes for $n=3$. The second
one has $n-1$ pairs and is the model at an old-wall node for $n\ge4$. For each model we
construct families of periodic orbits which are hyperbolic in their levels, transverse
homoclinic orbits to them, and transverse connections between them, which lead from the
neighbourhood of one edge of the node to the neighbourhood of the other. The statements
concern the models only: their transfer to the systems of Part~III is the subject of Part~VI.

The part is independent of the preceding ones, except for the theorems of
Section~\ref{sec:nhim}. The models are not written in a clock chart, and several letters
which in Parts~II and~III denote objects of the original system are used here with new
meanings, fixed at the beginning of each section. In particular, in this part $t$ is the time
of a model, and the value of a model Hamiltonian is denoted by $\mathcal E$ and is called the
\emph{level} of the model; the letter $E$ is reserved for the energy of the original system,
which does not appear in this part.

The periodic orbits and their invariant manifolds will be found as fixed points and
invariant curves of return maps which, after a rescaling of the momenta, are close to the
identity: they have the form $\id+\varsigma X+o(\varsigma)$, where $X$ is an explicit vector
field and the \emph{step} $\varsigma$ is a power of the small parameter. This section
contains the general facts about such maps: the convergence of their powers to the flow of
$X$, invariant graphs and fibres with constants which do not depend on the step, the
behaviour of saddles, and an identity for exact maps which yields intersections of invariant
curves without any lower bound for the splitting.

\subsection{Powers of a small step}\label{ss:powers}

\begin{lemma}[powers of a small step]\label{lem:powers}
Let $k\ge1$, let $\mathcal D\subset\R^N$ be open, let $X$ be a vector field on $\mathcal D$ of
class $C^{k+1}$ with bounded derivatives, with the flow $\phi^t$, and let
$f_\varsigma:\mathcal D\to\R^N$, $0<\varsigma\le\varsigma_0$, be maps of class $C^{k+1}$ such
that
\begin{equation}\label{eq:small-step}
 \omega(\varsigma):=\varsigma^{-1}\,\|f_\varsigma-\id-\varsigma X\|_{C^{k+1}(\mathcal D)}
 \longrightarrow0\qquad(\varsigma\to0).
\end{equation}
Let $\mathcal K\subset\mathcal D$ be compact and $T>0$, and suppose that
$\phi^t(\mathcal K)\subset\mathcal D$ for $0\le t\le T$. Then there are a compact
neighbourhood $\mathcal K'$ of\/ $\mathcal K$ and $\varsigma_1>0$ such that for
$\varsigma\le\varsigma_1$ the iterates $f_\varsigma^i$ with $0\le i\varsigma\le T$ are
defined on $\mathcal K'$, and
\[
 \sup_{0\le i\varsigma\le T}\bigl\|f_\varsigma^i-\phi^{i\varsigma}\bigr\|_{C^k(\mathcal K')}
 \longrightarrow0\qquad(\varsigma\to0).
\]
The rate of convergence depends only on $k$, $T$, $\omega$, the norm of $X$ in $C^{k+1}$ and
the distance from $\bigcup_{0\le t\le T}\phi^t(\mathcal K)$ to the boundary of\/
$\mathcal D$. If the maps $f_\varsigma$ are diffeomorphisms onto their images and
$\phi^{-t}(\mathcal K)\subset\mathcal D$ for $0\le t\le T$, the same holds for the inverse
maps and the flow in the negative time.
\end{lemma}

\begin{proof}
Let $2\rho$ be the distance from $\mathcal K_0=\bigcup_{0\le t\le T}\phi^t(\mathcal K)$ to
the boundary of\/ $\mathcal D$ \textup{(}we take $\rho\le1$\textup{)}, let $\mathcal K_1$ be
the closed $\rho$-neighbourhood of\/ $\mathcal K_0$, and let $\mathcal K'$ be a compact
neighbourhood of\/ $\mathcal K$ so small that $\phi^t(\mathcal K')$ lies in the
$\rho/2$-neighbourhood of\/ $\mathcal K_0$ for $0\le t\le T$. Put $f=f_\varsigma$ and
$\psi=\phi^\varsigma$. Since $X$ is of class $C^{k+1}$, we have
$\|\psi-\id-\varsigma X\|_{C^k(\mathcal K_1)}\le C\varsigma^2$, hence
\[
 \|f-\psi\|_{C^k(\mathcal K_1)}\le\varsigma\,\omega_1(\varsigma),\qquad
 \omega_1(\varsigma)=\omega(\varsigma)+C\varsigma .
\]
Write $f=\id+\varsigma G$, where $\|G\|_{C^{k+1}}\le C$. If $a,b:\mathcal K'\to\mathcal K_1$
are maps of class $C^k$ with $\|a\|_{C^k},\|b\|_{C^k}\le C_3$ such that the segments
$[a(u),b(u)]$ lie in $\mathcal K_1$, then
\[
 \|f\circ a-f\circ b\|_{C^k}\le\|a-b\|_{C^k}+\varsigma\,\|G\circ a-G\circ b\|_{C^k}
 \le(1+C_1\varsigma)\,\|a-b\|_{C^k},
\]
where $C_1$ depends on $C_3$ and on the norm of $G$ in $C^{k+1}$. Let $a_i=f^i$ and
$b_i=\phi^{i\varsigma}$ on $\mathcal K'$, and $e_i=\|a_i-b_i\|_{C^k(\mathcal K')}$. The maps
$b_i$ are bounded in $C^k$ for $i\varsigma\le T$. As long as $e_j\le\rho/2$ for $j\le i$,
the maps $a_j$ take values in $\mathcal K_1$, are bounded in $C^k$, and
\[
 a_{i+1}-b_{i+1}=\bigl(f\circ a_i-f\circ b_i\bigr)+(f-\psi)\circ b_i ,\qquad
 e_{i+1}\le(1+C_1\varsigma)\,e_i+C_2\,\varsigma\,\omega_1(\varsigma).
\]
Since $e_0=0$, this gives $e_i\le C_2\,\omega_1(\varsigma)\,(e^{C_1T}-1)/C_1$ for
$i\varsigma\le T$. For small $\varsigma$ the right-hand side is less than $\rho/2$, so the
induction does not stop, and it tends to zero. The argument has used only the bound for
$f-\psi$ in $C^k$ and the bound for $G$ in $C^{k+1}$. For the inverse maps we have
$f^{-1}=\id-\varsigma\,G\circ f^{-1}$, where $G\circ f^{-1}$ is bounded in $C^{k+1}$, and
\[
 f^{-1}-\psi^{-1}=\bigl(f^{-1}\circ\psi-f^{-1}\circ f\bigr)\circ\psi^{-1},\qquad
 \|f^{-1}-\psi^{-1}\|_{C^k}\le C\,\varsigma\,\omega_1(\varsigma)
\]
on the corresponding compact sets, by the same estimate for a composition. Hence the
argument applies to the maps $f_\varsigma^{-1}$ and the flow in the negative time.
\end{proof}

If the maps and the vector field depend on parameters, the lemma is applied to the maps
$(u,c)\mapsto(f_\varsigma(u,c),c)$; then the convergence holds together with the derivatives
with respect to the parameters.

\subsection{Invariant graphs and fibres for maps}\label{ss:maps-graph}
We need the analogues of Theorems~\ref{thm:graph} and~\ref{thm:fibres} for maps, with
constants which do not depend on the step. Let\/ $\mathsf E_c,\mathsf E_-,\mathsf E_+$ and
$\mathsf E=\mathsf E_c\times\mathsf E_-\times\mathsf E_+$ be as in Section~\ref{ss:graphs},
with $u=(c,y_-,y_+)$, $y=(y_-,y_+)$. Let $0<\varsigma\le1$ and
\begin{equation}\label{eq:map-system}
 \mathsf F(c,y_-,y_+)=\bigl(c+\varsigma R_c(u),\ A_-y_-+\varsigma R_-(u),\
 A_+y_++\varsigma R_+(u)\bigr),
\end{equation}
where $A_\pm$ are linear operators on $\mathsf E_\pm$, $A_+$ is invertible, and
$R=(R_c,R_-,R_+):\mathsf E\to\mathsf E$. Let $k\ge1$, $M\ge1$, $0<\mu\le1$, $\epsilon\ge0$,
$\varrho\ge0$, $C_2,\dots,C_{k+2}$ be numbers. We assume:
\begin{enumerate}[label=\textup{(D\arabic*)},leftmargin=*]
\item\label{D1} $\|A_-^i\|\le Me^{-\mu\varsigma i}$ and $\|A_+^{-i}\|\le Me^{-\mu\varsigma i}$
for all integers $i\ge0$;
\item\label{D2} $R$ is of class $C^{k+2}$, $\|DR\|\le\epsilon$ and $\|D^jR\|\le C_j$ for
$2\le j\le k+2$;
\item\label{D3} $|R_\pm(c,0)|\le\varrho$ for all $c$.
\end{enumerate}
An \emph{orbit} of\/ $\mathsf F$ is a sequence $(u_i)$, indexed by all the integers or by
the integers $i\ge0$, such that $u_{i+1}=\mathsf F(u_i)$. We put
\[
 \mu_0=\frac{\mu}{4(k+3)},\qquad\epsilon_0=\frac{\mu}{32(k+3)M}.
\]

\begin{theorem}[invariant graph and fibres of a map]\label{thm:maps}
Assume \ref{D1}--\ref{D3} and $\epsilon\le\epsilon_0$. Then:
\begin{enumerate}[label=\textup{(\alph*)},leftmargin=*]
\item For every $c_0\in\mathsf E_c$ there is exactly one orbit $(u_i)_{i\in\Z}$,
$u_i=(c_i,y_i)$, with the component $c_0$ of $u_0$ in $\mathsf E_c$ and
$\sup_ie^{-\mu_0\varsigma|i|}|y_i|<\infty$. We put $Z(c_0)=y_0$.
\item $|Z|\le12M\varrho/\mu$. The graph $\mathcal G=\{(c,Z(c))\}$ satisfies
$\mathsf F(\mathcal G)\subset\mathcal G$, and it contains every orbit $(u_i)_{i\in\Z}$ with
$\sup_i|y_i|<\infty$.
\item $Z$ is of class $C^k$, $\|DZ\|\le12M\epsilon/\mu$, and $\|D^jZ\|\le C'_j$ for
$2\le j\le k$, where $C_j'$ depends only on $k,M,\mu,C_2,\dots,C_j$.
\item If $R$ is invariant under a translation of\/ $\mathsf E_c$, so is $Z$.
\item Let $(V_i)_{i\ge0}$ be an orbit on $\mathcal G$, $V_0=(c_0,Z(c_0))$. For every
$\xi\in\mathsf E_-$ there is exactly one orbit $(u_i)_{i\ge0}$ such that the component of
$u_0-V_0$ in $\mathsf E_-$ is $\xi$ and
$\sup_{i\ge0}e^{\mu\varsigma i/2}|u_i-V_i|<\infty$; it satisfies
$|u_i-V_i|\le2M|\xi|\,e^{-\mu\varsigma i/2}$. The map
$(c_0,\xi)\mapsto\mathsf W^s(c_0;\xi)=u_0$ is of class $C^k$; its derivatives with respect to
$\xi$ alone are bounded in terms of $k,M,\mu,C_2,\dots,C_{k+2}$, and for every $\bar\xi>0$ all
its derivatives of orders at most $k$ are bounded on the set $\{|\xi|\le\bar\xi\}$ in terms of
these numbers and $\bar\xi$. The components in
$\mathsf E_c\times\mathsf E_+$ of\/ $\mathsf W^s(c_0;\xi)-V_0$ and their derivatives in $\xi$
are bounded by $C M^2\epsilon\mu^{-1}|\xi|$ and by $CM^2\epsilon\mu^{-1}$, with an absolute
constant $C$. Every orbit $(u_i)_{i\ge0}$ with
$\sup_{i\ge0}e^{\mu\varsigma i/4}|u_i-V_i|<\infty$ is one of these.
\item The statements of\/ \textup{(e)} hold for the orbits $(V_i)_{i\le0}$ on $\mathcal G$
and the sequences $(u_i)_{i\le0}$ with $u_{i+1}=\mathsf F(u_i)$ for $i<0$, with the roles
of\/ $\mathsf E_-$ and $\mathsf E_+$ exchanged; the corresponding map is denoted by
$\mathsf W^u$.
\end{enumerate}
All the constants are independent of the step $\varsigma\in(0,1]$.
\end{theorem}

\begin{proof}
The proof repeats those of Theorems~\ref{thm:graph} and~\ref{thm:fibres}, with sums in place
of integrals; we indicate the estimates which replace \eqref{eq:K-norm}. For $\rho\ge0$ let
$\mathfrak X_\rho$ be the space of the sequences $u=(u_i)_{i\in\Z}$ in $\mathsf E$ with
$\|u\|_\rho=\sup_ie^{-\rho\varsigma|i|}|u_i|<\infty$, and let $\mathcal K_\varsigma$ be the
operator which maps a sequence $\phi=(\phi_c,\phi_-,\phi_+)$ to the sequence with the
components
\[
 \varsigma\sum_{0\le j<i}\phi_{c,j}\ \ (i\ge0),\quad-\varsigma\sum_{i\le j<0}\phi_{c,j}\ \
 (i<0);\qquad\varsigma\sum_{j<i}A_-^{\,i-1-j}\phi_{-,j};\qquad
 -\varsigma\sum_{j\ge i}A_+^{\,i-1-j}\phi_{+,j} .
\]
A sequence $u\in\mathfrak X_{\mu_0}$ is an orbit with the given $c_0$ if and only if
$u=(c_0,0,0)+\mathcal K_\varsigma[R(u)]$, where $R(u)=(R(u_i))_i$; this is verified as for
\eqref{eq:LP}. Let $0<\rho<\mu$. Since $e^{\rho\varsigma}-1\ge\rho\varsigma$, the first
component of\/ $\mathcal K_\varsigma\phi$ is bounded by
$\rho^{-1}e^{\rho\varsigma|i|}\|\phi\|_\rho$. Since
$1-e^{-x}\ge x/2$ for $0\le x\le1$, by \ref{D1} the second one is bounded by
\[
 \varsigma M\sum_{n\ge0}e^{-\mu\varsigma n}e^{\rho\varsigma(|i|+n+1)}\,\|\phi\|_\rho
 =\frac{\varsigma Me^{\rho\varsigma}}{1-e^{-(\mu-\rho)\varsigma}}\,e^{\rho\varsigma|i|}\,
 \|\phi\|_\rho\le\frac{6M}{\mu-\rho}\,e^{\rho\varsigma|i|}\,\|\phi\|_\rho ,
\]
and the third one, in the same way, by $2M(\mu-\rho)^{-1}e^{\rho\varsigma|i|}\|\phi\|_\rho$.
Hence
\begin{equation}\label{eq:K-norm-maps}
 \|\mathcal K_\varsigma\|_{\mathfrak X_\rho\to\mathfrak X_\rho}
 \le\max\Bigl(\frac1\rho,\frac{6M}{\mu-\rho}\Bigr)\le\frac{8(k+3)M}{\mu}=\frac1{4\epsilon_0}
 \qquad\text{for }\mu_0\le\rho\le(k+3)\mu_0 .
\end{equation}
With this estimate the proof of Theorem~\ref{thm:graph} gives \textup{(a)--(d)}; the
constants $12$ come from $6M/(\mu-\mu_0)\le7M/\mu$ and from the factors $\frac43$ and $2$ of
that proof.

For \textup{(e)} we consider the sequences $\eta_i=u_i-V_i$, $i\ge0$, with the norms
$\sup_{i\ge0}e^{\rho\varsigma i}|\eta_i|$, $\mu/4\le\rho\le3\mu/4$, and the equations
\[
 \eta_{-,i}=A_-^i\xi+\varsigma\sum_{0\le j<i}A_-^{\,i-1-j}\Theta_{-,j},\qquad
 \eta_{+,i}=-\varsigma\sum_{j\ge i}A_+^{\,i-1-j}\Theta_{+,j},\qquad
 \eta_{c,i}=-\varsigma\sum_{j\ge i}\Theta_{c,j},
\]
where $\Theta_j=R(V_j+\eta_j)-R(V_j)$. The three operators have norms at most
$6M/(\mu-\rho)$, $3M/(\mu+\rho)$ and $2/\rho$, hence at most $24M/\mu$, and
$24M\epsilon_0/\mu<\frac14$. The rest of the proof of Theorem~\ref{thm:fibres} is
unchanged. For \textup{(f)} we consider the sequences $\eta_i=u_i-V_i$, $i\le0$, with the
norms $\sup_{i\le0}e^{\rho\varsigma|i|}|\eta_i|$ and the equations
\[
 \eta_{+,i}=A_+^{\,i}\xi-\varsigma\sum_{i\le j<0}A_+^{\,i-1-j}\Theta_{+,j},\qquad
 \eta_{-,i}=\varsigma\sum_{j<i}A_-^{\,i-1-j}\Theta_{-,j},\qquad
 \eta_{c,i}=\varsigma\sum_{j<i}\Theta_{c,j},
\]
where now $\xi$ is the component of $u_0-V_0$ in\/ $\mathsf E_+$; the operators satisfy the
same bounds. The map\/ $\mathsf F$ need not be invertible.
\end{proof}

\begin{remark}\label{rem:maps}
\begin{enumerate}[label=\textup{(\arabic*)},leftmargin=*]
\item The hypotheses are adapted to maps which are close to the identity:
if\/ $\mathsf F=\id+\varsigma\,(L+\text{small})$ with a linear vector field $L$ which is
hyperbolic in the directions of $y$, then in a suitable norm
$A_\pm=\id+\varsigma L_\pm$ satisfy \ref{D1} with $M=1$ for small $\varsigma$. For
$\varsigma=1$ the theorem is the usual theorem on the invariant manifold of a map which is
normally hyperbolic at a graph.
\item As in Remark~\ref{rem:graph-parameters}, parameters are included in $c$, with zero
components of $R_c$. If $R_c=0$, the weights are not needed for the component $c$, and the
contraction argument of\/ \textup{(e)} works in the space of bounded sequences. Hence in
this case every orbit $(u_i)_{i\ge0}$ with a bounded sequence $(y_i)$ lies on a fibre\/
$\mathsf W^s(c_0;\cdot)$.
\end{enumerate}
\end{remark}

\subsection{Saddles of a small step}\label{ss:saddles}
Let $\mathcal D\subset\R^N$ and $\mathcal C\subset\R^{N'}$ be open, and let
$f_\varsigma:\mathcal D\times\mathcal C\to\R^N$, $0<\varsigma\le\varsigma_0$, be a family of
maps depending on the parameter $c\in\mathcal C$, of class $C^{k+2}$ in $(u,c)$ for every
$\varsigma$, where $k\ge2$ is an integer. Let $X(\cdot,c)$ be vector fields on $\mathcal D$
which are bounded in $C^{k+2}(\mathcal D)$ and depend continuously on $c$ in this space. We
assume that
\begin{equation}\label{eq:small-step-par}
 \sup_{c\in\mathcal C}\ \varsigma^{-1}\,
 \|f_\varsigma(\cdot,c)-\id-\varsigma X(\cdot,c)\|_{C^{k+2}(\mathcal D)}
 \longrightarrow0\qquad(\varsigma\to0).
\end{equation}
No bound for the derivatives of $f_\varsigma$ with respect to $c$ is assumed. Let $\phi^t_c$
be the flow of $X(\cdot,c)$. Let $\mathcal C'\subset\mathcal C$ be compact, and let
$O(c)\in\mathcal D$, $c\in\mathcal C'$, be an equilibrium of $X(\cdot,c)$ which depends
continuously on $c$ and is hyperbolic: the matrix $L(c)=D_uX(O(c),c)$ has no eigenvalues on
the imaginary axis. Let $E^s(c)$ and $E^u(c)$ be its stable and unstable subspaces. We fix
$\mu\in(0,1]$ such that the real parts of the eigenvalues of the matrices $L(c)$,
$c\in\mathcal C'$, are greater than $4\mu$ in absolute value, and we use on $\R^N$ the norms
$|v|_c=\max(|v^s|_c,|v^u|_c)$, where $v=v^s+v^u$ with $v^s\in E^s(c)$, $v^u\in E^u(c)$, and
\[
 |y|_c=\sup_{t\ge0}e^{2\mu t}\,\bigl|e^{tL(c)}y\bigr|\quad(y\in E^s(c)),\qquad
 |y|_c=\sup_{t\ge0}e^{2\mu t}\,\bigl|e^{-tL(c)}y\bigr|\quad(y\in E^u(c)),
\]
with the Euclidean norm on the right. These norms are equivalent to the Euclidean norm
uniformly in $c\in\mathcal C'$ and depend continuously on $c$, and for $t\ge0$
\[
 \bigl\|e^{tL(c)}|_{E^s(c)}\bigr\|_c\le e^{-2\mu t},\qquad
 \bigl\|e^{-tL(c)}|_{E^u(c)}\bigr\|_c\le e^{-2\mu t} .
\]

\begin{proposition}[saddles of a small step]\label{prop:saddle-step}
There are $\rho>0$ and $\varsigma_1>0$ such that for $\varsigma\le\varsigma_1$ and
$c\in\mathcal C'$ the following holds.
\begin{enumerate}[label=\textup{(\alph*)},leftmargin=*]
\item The map $f_\varsigma(\cdot,c)$ has exactly one fixed point $O_\varsigma(c)$ in the
$\rho$-neighbourhood of $O(c)$. It is of class $C^{k+2}$ in $c$, it tends to $O(c)$
uniformly as $\varsigma\to0$, and the derivative of $f_\varsigma(\cdot,c)$ at this point
has no eigenvalues on the unit circle.
\item There is a map of class $C^k$ from the ball of radius $2\rho$ of $E^s(c)$ to
$E^u(c)$, depending on $c$ so that it is of class $C^k$ in the point and in $c$, with the
following property. The set $W^s_\rho(c)$ of the points $u$ such that
$|f_\varsigma^i(u,c)-O_\varsigma(c)|_c\le\rho$ for all $i\ge0$ is contained in the graph of
this map, attached at $O_\varsigma(c)$, and it contains the part of the graph over the ball
of radius $\rho/2$. The points of $W^s_\rho(c)$ tend to $O_\varsigma(c)$ under the
iterations. The same holds for the set
$W^u_\rho(c)$ of the points which have a backward orbit in the $\rho$-neighbourhood of
$O_\varsigma(c)$, with $E^u(c)$ in place of $E^s(c)$. Here and in \textup{(c)} the balls and
the neighbourhoods are taken in the norm $|\cdot|_c$. The norms in $C^k$ of these graphs,
as functions of the point for a fixed $c$, are bounded uniformly in $\varsigma$ and $c$.
\item As $\varsigma\to0$, the graphs of\/ \textup{(b)} over the balls of radius $\rho/2$
converge in $C^{k-1}$, uniformly in $c\in\mathcal C'$, to the local stable and unstable
manifolds of the equilibrium $O(c)$ of the flow. Moreover, for every $T\ge0$ such that $\phi^t_c$ is defined on the local unstable
manifold for $0\le t\le T$ and $c\in\mathcal C'$, the images of the parts of the unstable
graphs over the balls of radius $\rho/2$ under
$f_\varsigma^i(\cdot,c)$, $i=\lfloor T/\varsigma\rfloor$, converge in $C^{k-1}$ to the image
of the local unstable manifold under $\phi^T_c$, as discs parametrized by the ball of radius
$\rho/2$ of $E^u(c)$, uniformly in $c\in\mathcal C'$. If the maps are diffeomorphisms, the
same holds for the stable manifolds and the negative powers.
\item If $X$ is of class $C^{k+2}$ in $(u,c)$ and the convergence \eqref{eq:small-step-par}
holds in $C^{k+2}(\mathcal D\times\mathcal C)$, that is, together with the derivatives with
respect to $c$, then the graphs of\/ \textup{(b)} are bounded in $C^k$ as functions of the
point and of $c$, and the convergences of\/ \textup{(c)} hold in $C^{k-1}$ with respect to
the point and $c$ jointly.
\end{enumerate}
\end{proposition}

\begin{proof}
(a) The map $\varsigma^{-1}(f_\varsigma-\id)$ tends to $X$ in $C^{k+2}$, and the zero $O(c)$
of $X(\cdot,c)$ is nondegenerate. The first assertions follow from the implicit function
theorem. The derivative at the fixed point is $\id+\varsigma(L(c)+o(1))$; an eigenvalue
$\nu$ of $L(c)+o(1)$ has a real part bounded away from zero, and
$|1+\varsigma\nu|^2=1+2\varsigma\re\nu+\varsigma^2|\nu|^2\ne1$ for small $\varsigma$.

(b) It is sufficient to consider the parameters in a small neighbourhood of a point
$c_0\in\mathcal C'$. We write $L_0=L(c_0)$ and use the coordinates $v=u-O_\varsigma(c)$,
$v=(y_-,y_+)\in E^s(c_0)\oplus E^u(c_0)$, with the norm $|\cdot|_{c_0}$, in which
$\|e^{tL_0}|_{E^s(c_0)}\|\le e^{-2\mu t}$ and $\|e^{-tL_0}|_{E^u(c_0)}\|\le e^{-2\mu t}$ for
$t\ge0$. For a number $\varepsilon\in(0,1]$ we use the parameter
$c'=(c-c_0)/\varepsilon$. Then the map is
\[
 (v,c')\longmapsto\bigl(v+\varsigma L_0v+\varsigma N_\varsigma(v,c'),\ c'\bigr),\qquad
 N_\varsigma(0,c')=0 ,
\]
where $\|D_vN_\varsigma\|\le C|v|+o(1)$ as $\varsigma\to0$ and $c\to c_0$, and the
derivatives of $N_\varsigma$ with respect to $v$ of orders at most $k+2$ are bounded. For a
fixed $\varsigma$ we choose $\varepsilon$ so small that the derivatives of $N_\varsigma$ of
orders at most $k+2$ which contain a differentiation in $c'$ are at most $\varsigma$ on the
set $|v|\le3\rho$, $|c'|\le2$. The operators $A_\pm=\id+\varsigma L_0|_{E^{s,u}}$ satisfy
\ref{D1} with $M=1$ for small $\varsigma$, because
$\|\id+\varsigma L_0|_{E^s}\|\le e^{-2\mu\varsigma}+C\varsigma^2$ and similarly for the
inverse on $E^u$. We multiply $N_\varsigma$ by a cut-off function which is equal to one for
$|v|\le2\rho$, $|c'|\le1$ and vanishes for $|v|\ge3\rho$ or $|c'|\ge2$. For small $\rho$ and
$\varsigma$ and for $c_0$ in a small neighbourhood of a given point the hypotheses of
Theorem~\ref{thm:maps} hold, with the parameter $c'$ in the role of the central variable,
$R_c=0$ and $\varrho=0$, and with constants which do not depend on $\varsigma$ and
$\varepsilon$. The invariant graph is $\{v=0\}$, and the fibres\/
$\mathsf W^s(c';\cdot)$ and\/ $\mathsf W^u(c';\cdot)$ of its points are graphs over
$E^s(c_0)$ and $E^u(c_0)$ of class $C^k$ in the point and in $c'$, with bounds independent
of $\varsigma$ and with slopes at most $C\rho+o(1)$. By Remark~\ref{rem:maps}(2) the fibre\/
$\mathsf W^s(c';\cdot)$ contains every point whose forward orbit under the modified map is
bounded, and by Theorem~\ref{thm:maps}(e) with $M=1$ the forward orbits of its points with\/
$|\xi|\le\rho/2$ stay in the ball $|v|\le\rho$; in this ball the map has not been modified,
which gives the description of $W^s_\rho(c)$ for $c=c_0$. Since the slopes are small, these
sets are also graphs over $E^s(c)$ and $E^u(c)$. For $c$ close to $c_0$ we have
$|\cdot|_{c_0}\le\frac32|\cdot|_c$. Hence the forward orbits of the points of\/ $W^s_\rho(c)$
lie in the ball $|v|_{c_0}\le2\rho$, where the map has not been modified, so these points
lie on the fibre. Moreover, the part of the graph over the ball of radius $\rho/2$ of
$E^s(c)$ coincides with the corresponding part of the graph constructed in the same way with
$c$ in place of $c_0$: the latter part consists of points whose orbits stay in the ball
$|v|_c\le\rho$, hence in the part of the space where neither map has been modified, and
converge to $O_\varsigma(c)$ at the rate $e^{-\mu\varsigma i/2}$, so by the uniqueness in
Theorem~\ref{thm:maps}(e) they lie on the graph constructed with $c_0$, which is a graph over
$E^s(c)$ as well. This gives the description of $W^s_\rho(c)$ for all $c$ close to $c_0$.
The smoothness in $c'$ is the smoothness in $c$; only the bounds for the
derivatives in $c$ depend on $\varepsilon$, that is, on the family. The maps obtained near
finitely many points $c_0$ which cover $\mathcal C'$ coincide over the balls of radius
$\rho/2$, and their graphs contain $W^s_\rho(c)$; hence a partition of unity in $c$ gives one
map with the properties of (b).

(c) By (b) the graphs over the balls of radius $\rho/2$ are bounded in $C^k$, hence
precompact in $C^{k-1}$. Let a sequence of them, with $\varsigma\to0$ and $c\to c_0$,
converge; since $X(\cdot,c)$ depends continuously on $c$, the maps of the sequence satisfy
\eqref{eq:small-step} with the field $X(\cdot,c_0)$, and we write $c$ for $c_0$. By Lemma~\ref{lem:powers}, for every $t\ge0$ the
maps $f_\varsigma^{\lfloor t/\varsigma\rfloor}$ converge to $\phi^t_c$ uniformly on a
neighbourhood of $O(c)$ as long as the orbit stays in $\mathcal D$. Hence the forward
orbits under the flow of the points of the limit graph stay in the closed $\rho$-ball. Thus
the limit graph is contained in the local stable manifold of $O(c)$, and being a graph over
the same domain it coincides with it. The same argument applies to the unstable graphs. The
last assertions follow from Lemma~\ref{lem:powers}, applied with $k+1$ in place of $k$.

(d) Under the stronger hypothesis the derivatives of $N_\varsigma$ with respect to $c$ are
bounded and $\|D_{(v,c)}N_\varsigma\|\le C(|v|+|c-c_0|)+o(1)$, so the argument of (b) works
with $\varepsilon=1$ on a neighbourhood of $c_0$ whose size does not depend on $\varsigma$.
This gives bounds in $C^k$ with respect to the point and $c$, and the compactness argument
of (c) applies to the graphs as functions of both; Lemma~\ref{lem:powers} is applied to the
maps $(u,c)\mapsto(f_\varsigma(u,c),c)$.
\end{proof}

\begin{remark}\label{rem:saddle-step}
\begin{enumerate}[label=\textup{(\arabic*)},leftmargin=*]
\item \emph{Invariance of the arcs.} A step maps an inner part of a local unstable manifold,
and of each of its images under the powers of the map, into a slightly larger part of the
same manifold: for small $\varsigma$ the image of a point of\/ $W^u_\rho(c)$ which lies at a
distance less than $\rho/2$ from $O_\varsigma(c)$ belongs to $W^u_\rho(c)$,
since a step moves every point by at most $C\varsigma$ and the backward orbit of the image
passes through the original point. By the definition,
$f_\varsigma(W^s_{\rho}(c),c)\subset W^s_\rho(c)$, and\/ $W^u_\rho(c)$ contains the preimages
of its points.
\item \emph{Sequences.} Lemma~\ref{lem:powers} and Proposition~\ref{prop:saddle-step} are
formulated for families indexed by the step, but the proofs use only the relations
\eqref{eq:small-step} and \eqref{eq:small-step-par}. Hence the statements hold for every
sequence of maps $f_j$ with steps $\varsigma_j\to0$ such that
$\varsigma_j^{-1}\|f_j-\id-\varsigma_jX\|\to0$ in the corresponding norm. In the
applications the maps depend on several small quantities, and the limit field depends on
parameters which range in a compact set. A threshold which is uniform with respect to all of
them is then obtained by contradiction: a sequence of maps which violates a conclusion has a
subsequence along which the limit fields converge, and the statements apply to this
subsequence with the limit of the fields as $X$.
\end{enumerate}
\end{remark}

\subsection{Exact maps and the area identity}\label{ss:exact}
Let $\mathcal A$ be an open subset of the cylinder $\T\times\R$ or of the plane, with the
coordinates $(q,p)$. A map $f=(Q,P):\mathcal A\to\T\times\R$ of class $C^1$ is \emph{exact}
if there is a function $S\in C^1(\mathcal A)$ such that
\begin{equation}\label{eq:exact}
 f^*(p\,dq)-p\,dq=P\,dQ-p\,dq=dS .
\end{equation}
An exact map preserves the area form $dp\wedge dq$. Let $O\in\mathcal A$ be a fixed point of
$f$, and let $\Gamma_u,\Gamma_s\subset\mathcal A$ be two embedded arcs of class $C^1$ which
begin at $O$. For a point $a$ of one of these arcs we denote by $[O,a]$ the sub-arc from $O$
to $a$, and we call $a$ \emph{admissible} if $f$ is injective on $[O,a]$ and maps it into
the same arc; then $f([O,a])=[O,f(a)]$. In the applications $\Gamma_u$ and $\Gamma_s$ are
arcs of the unstable and of the stable curve of a saddle. Suppose that over an interval
$\mathsf I$ of the coordinate $q$ the arcs have parts which are graphs
\[
 \Gamma_u:\ p=f_u(q),\qquad\Gamma_s:\ p=f_s(q),\qquad q\in\mathsf I ,
\]
such that the vertical segments between the two graphs lie in $\mathcal A$. We call
$\mathsf I$, with these two graphs, a \emph{window} \textup{(}Figure~\ref{fig:window}\textup{)}, and
\[
 d(q)=f_u(q)-f_s(q)
\]
the \emph{splitting function} of the window. A zero of $d$ is a point of intersection of the
two arcs, and the intersection is transversal if and only if the zero is simple.

\begin{lemma}[area identity]\label{lem:area}
Let $q\in\mathsf I$ be such that the points $a_u=(q,f_u(q))$ and $a_s=(q,f_s(q))$ are
admissible, their images lie on the graphs over\/ $\mathsf I$, and $f$ maps the vertical
segment between them into the part of\/ $\mathcal A$ over $\mathsf I$. Let
$Q_u=Q(a_u)$. Then
\begin{equation}\label{eq:area}
 \int_q^{Q_u}d(v)\,dv
 =\int_{f_s(q)}^{f_u(q)}\bigl[P(q,p)-f_s\bigl(Q(q,p)\bigr)\bigr]\,\partial_pQ(q,p)\,dp .
\end{equation}
\end{lemma}

Here the values of $Q$ are taken in the lift of\/ $\mathsf I$ which contains $q$.

\input{figures/fig-window}

\begin{proof}
For a point $a\in\Gamma_u$ let $\alpha_u(a)$ be the integral of $p\,dq$ along $[O,a]$. If $a$
is admissible, then $f$ maps $[O,a]$ onto $[O,f(a)]$, and by \eqref{eq:exact}
\[
 \alpha_u(f(a))=\alpha_u(a)+S(a)-S(O);
\]
the same holds for the analogous function $\alpha_s$ on $\Gamma_s$. Over the window we
regard $\alpha_u$ and $\alpha_s$ as functions of $q$; then
$\alpha_u'-\alpha_s'=f_u-f_s=d$. Let $Q_s=Q(a_s)$. Subtracting the two relations for $a_u$
and $a_s$ we get
\[
 \alpha_u(Q_u)-\alpha_s(Q_s)=\alpha_u(q)-\alpha_s(q)+S(a_u)-S(a_s).
\]
On the left $\alpha_s(Q_s)=\alpha_s(Q_u)-\int_{Q_s}^{Q_u}f_s(v)\,dv$. Hence
\[
 \int_q^{Q_u}d(v)\,dv=S(a_u)-S(a_s)-\int_{Q_s}^{Q_u}f_s(v)\,dv .
\]
By \eqref{eq:exact}, $\partial_pS=P\,\partial_pQ$, so
$S(a_u)-S(a_s)=\int_{f_s(q)}^{f_u(q)}P\,\partial_pQ\,dp$; and the substitution $v=Q(q,p)$
gives $\int_{Q_s}^{Q_u}f_s(v)\,dv=\int_{f_s(q)}^{f_u(q)}f_s(Q(q,p))\,\partial_pQ(q,p)\,dp$.
\end{proof}

The bracket in \eqref{eq:area} vanishes at $p=f_s(q)$, because the image of the point $a_s$
lies on the graph of $f_s$. Therefore the right-hand side is quadratic in the splitting,
while the left-hand side is linear in it unless $d$ changes sign. This gives intersections.

\begin{lemma}[zeros of the splitting]\label{lem:splitting}
In the situation of Lemma~\textup{\ref{lem:area}} let\/ $\mathsf I'\subset\mathsf I$ be an
interval such that the hypothesis of the lemma holds for every $q\in\mathsf I'$, and let
$c_1,C_3,M_1$ be positive numbers such that
\[
 |Q_u(q)-q|\ge c_1\quad(q\in\mathsf I'),\qquad
 \sup\bigl|\partial_p\bigl[P-f_s\circ Q\bigr]\bigr|\cdot\sup|\partial_pQ|\le C_3,\qquad
 1+\sup_{\mathsf I}|d'|\le M_1 ,
\]
where the suprema in the second inequality are taken over the vertical segments over\/
$\mathsf I'$. If
\begin{equation}\label{eq:splitting-small}
 C_3\,\sup_{\mathsf I}|d|<c_1\qquad\text{and}\qquad2M_1C_3<1 ,
\end{equation}
then:
\begin{enumerate}[label=\textup{(\alph*)},leftmargin=*]
\item for every $q\in\mathsf I'$ the function $d$ has a zero in the closed interval between
$q$ and $Q_u(q)$;
\item if $q_0\in\mathsf I'$ and $d(q_0)=0$, then $\int_{q_0}^{Q_u(q_0)}d(v)\,dv=0$;
\item if, in addition, $\mathsf I'$ contains the closed interval between some point $q$ and
$Q_u(q)$, the function $d$ is of class $C^2$, and there is no point of\/ $\mathsf I$ at which
$d=d'=d''=0$, then $d$ has a simple zero in $\mathsf I$.
\end{enumerate}
\end{lemma}

\begin{proof}
(a) Suppose that $d$ has no zero between $q$ and $Q_u=Q_u(q)$; in particular $d(q)\ne0$. On
the part of this interval of length $\min\{c_1,|d(q)|/(2M_1)\}$ adjacent to $q$ we have
$|d|\ge|d(q)|/2$, and $d$ has a constant sign on the whole interval. Hence the left-hand side
of \eqref{eq:area} is at least $\frac12|d(q)|\min\{c_1,|d(q)|/(2M_1)\}$ in absolute value.
The bracket on the right vanishes at $p=f_s(q)$, so the right-hand side is at most
$\frac12C_3|d(q)|^2$. This contradicts \eqref{eq:splitting-small} in each of the two cases
of the minimum.

(b) For $q=q_0$ the right-hand side of \eqref{eq:area} vanishes.

(c) By (a) there is a zero $q_0\in\mathsf I'$, and by (b) the integral of $d$ over an
interval of length at least $c_1$ vanishes. By the assumption the zeros of $d$ are isolated and of order at
most two, so $d$ is not identically zero on this interval and must change its sign there. A
zero at which $d$ changes its sign has an odd order, hence it is simple.
\end{proof}

In the applications $f=\id+\varsigma X+o(\varsigma)$, the two arcs converge in $C^1$ to one
and the same arc of a homoclinic loop of the field $X$, and the window is a part of this arc
on which the first component of $X$ does not vanish. Then $c_1\ge c\,\varsigma$,
$C_3\le C\varsigma$, $\sup|d|\to0$ and $M_1\to1$, so that \eqref{eq:splitting-small} holds
for small $\varsigma$, however small the splitting may be. The condition of\/ \textup{(c)}
will be achieved by a choice of the correction $\Psi$.

\subsection{Variation of a leaf under a change of the potential}\label{ss:variation}
The correction changes the potential of a model. Its effect on an invariant manifold is
described by the following formula, which we state for an arbitrary number $N$ of degrees of
freedom. Let $(q,p)\in\T^N\times\R^N$, let\/ $\mathsf H(q,p)$ be a Hamiltonian of class $C^3$,
let $W$ be a function of class $C^3$ on $\T^N$, and let\/ $\mathsf H_\varepsilon=\mathsf
H+\varepsilon W(q)$. We write $X_\varepsilon$ for the Hamiltonian vector field of\/
$\mathsf H_\varepsilon$, so that the vector field of the function $W$ is
$(X_\varepsilon-X_0)/\varepsilon$; it has no components along $q$. Let $\mathcal E\in\R$, let\/
$\mathsf A\subset\R^{N-1}$ be a ball, and let
\[
 \mathsf D=\{(t,a):\ a\in\mathsf A,\ t<t_2(a)\}
\]
with a continuous function $t_2$. A \emph{family of leaves} is a family of maps
$\Phi_\varepsilon:\mathsf D\to\T^N\times\R^N$, $|\varepsilon|<\varepsilon_0$, of class $C^2$
in $(t,a,\varepsilon)$, such that
\begin{enumerate}[label=\textup{(L\arabic*)},leftmargin=*]
\item\label{L1} $\partial_t\Phi_\varepsilon=X_\varepsilon\circ\Phi_\varepsilon$ and\/
$\mathsf H_\varepsilon\circ\Phi_\varepsilon=\mathcal E$;
\item\label{L2} $\Phi_\varepsilon^*(dp\wedge dq)=0$;
\item\label{L3} there is a continuous function $t_0<t_2$ on\/ $\mathsf A$ such that
$\Phi_\varepsilon(t,a)=\Phi_0(t,a)$ for $t\le t_0(a)$.
\end{enumerate}
Thus the leaves lie in the levels $\mathcal E$ of the Hamiltonians\/ $\mathsf H_\varepsilon$,
are invariant and Lagrangian, and do not depend on $\varepsilon$ before the time $t_0$. Note
that \ref{L1} and \ref{L3} imply that $W$ and its gradient vanish at the points
$q(\Phi_0(t,a))$ with $t\le t_0(a)$, since there
$X_\varepsilon\circ\Phi_0=\partial_t\Phi_0=X_0\circ\Phi_0$ and
$\mathsf H_\varepsilon\circ\Phi_0=\mathsf H_0\circ\Phi_0$; in the applications $W$ vanishes on a
neighbourhood of these points. By
\ref{L2} there are functions $\mathcal S_\varepsilon$ on\/ $\mathsf D$ with
$d\mathcal S_\varepsilon=\Phi_\varepsilon^*(p\cdot dq)$, and by \ref{L3} they can be chosen
so that $\mathcal S_\varepsilon=\mathcal S_0$ for $t\le t_0(a)$.

\begin{lemma}[variation of a leaf]\label{lem:variation}
For a family of leaves, at $\varepsilon=0$,
\begin{equation}\label{eq:variation}
 \partial_\varepsilon\mathcal S_\varepsilon(t,a)
 -(p\cdot dq)\bigl(\partial_\varepsilon\Phi_\varepsilon(t,a)\bigr)
 =-\int_{t_0(a)}^{t}W\bigl(q(\Phi_0(\tau,a))\bigr)\,d\tau .
\end{equation}
\end{lemma}

\begin{proof}
Let $\lambda=p\cdot dq$, let $\xi=\partial_\varepsilon\Phi_\varepsilon|_{\varepsilon=0}$, a
vector field along $\Phi_0$, and let $X_W=(X_\varepsilon-X_0)/\varepsilon$ be the vector
field of $W$; since it has no components along $q$, we have $\lambda(X_W)=0$. By the
definition $\partial_t\mathcal S_\varepsilon=\lambda(X_\varepsilon)\circ\Phi_\varepsilon$,
hence at $\varepsilon=0$
\[
 \partial_t\,\partial_\varepsilon\mathcal S_\varepsilon=d\bigl(\lambda(X_0)\bigr)(\xi)
 +\lambda(X_W)=d\bigl(\lambda(X_0)\bigr)(\xi).
\]
The field $\xi$ satisfies the equation in variations of\/ $X_0$ with the additional term
$X_W$, so the derivative of the function $\lambda(\xi)$ along the flow is
$(\mathcal L_{X_0}\lambda)(\xi)+\lambda(X_W)=(\mathcal L_{X_0}\lambda)(\xi)$. Since
$\iota_{X_0}(dp\wedge dq)=-d\mathsf H$, we have
$\mathcal L_{X_0}\lambda=d(\lambda(X_0))-d\mathsf H$. Therefore the left-hand side $\beta$
of \eqref{eq:variation} satisfies $\partial_t\beta=d\mathsf H(\xi)$. Differentiating
\ref{L1} in $\varepsilon$ we get $d\mathsf H(\xi)+W=0$ along $\Phi_0$. Thus
$\partial_t\beta=-W\circ q\circ\Phi_0$, and $\beta=0$ for $t\le t_0(a)$ by \ref{L3}.
\end{proof}

We shall use the lemma in the following form. Let $x$ be one of the angles, $q=(x,q')$,
$p=(p_x,p')$, and let\/ $\mathsf U$ be an open subset of the space of the variables $q'$.
Suppose that for every $\varepsilon$ the part of the leaf which lies over the section
$\{x=x_0\}$ is a graph over\/ $\mathsf U$: there are functions $t_\varepsilon(q')$,
$a_\varepsilon(q')$ of class $C^2$ in $(q',\varepsilon)$ such that the point
$\Phi_\varepsilon(t_\varepsilon(q'),a_\varepsilon(q'))$ has the coordinates
$x=x_0$ and $q'$. Let $p'=\pi_\varepsilon(q')$ be its momenta and
$\alpha_\varepsilon(q')=\mathcal S_\varepsilon(t_\varepsilon(q'),a_\varepsilon(q'))$.

\begin{corollary}\label{cor:variation}
In this situation $\pi_\varepsilon=\partial_{q'}\alpha_\varepsilon$, and at $\varepsilon=0$
\begin{equation}\label{eq:variation-section}
 \partial_\varepsilon\alpha_\varepsilon(q')=-\int_{t_0}^{t_*(q')}W\,d\tau ,\qquad
 \partial_\varepsilon\pi_\varepsilon(q')=-\partial_{q'}\int_{t_0}^{t_*(q')}W\,d\tau ,
\end{equation}
where the integral of $W\circ q$ is taken along the orbit $\tau\mapsto\Phi_0(\tau,a_0(q'))$
of the unperturbed leaf from the time $t_0(a_0(q'))$ of\/ \ref{L3} to the time
$t_*(q')=t_\varepsilon(q')|_{\varepsilon=0}$ at which it reaches the section over the
point $q'$.
\end{corollary}

\begin{proof}
On the section $dx=0$, so the pull-back of $p\cdot dq$ under
$q'\mapsto\Phi_\varepsilon(t_\varepsilon(q'),a_\varepsilon(q'))$ is
$\pi_\varepsilon\cdot dq'$; on the other hand it is $d\alpha_\varepsilon$. Further,
\[
 \partial_\varepsilon\alpha_\varepsilon=\partial_\varepsilon\mathcal S_\varepsilon
 +d\mathcal S_0\bigl(\partial_\varepsilon(t_\varepsilon,a_\varepsilon)\bigr)
 =\partial_\varepsilon\mathcal S_\varepsilon
 +\lambda\bigl(D\Phi_0\,\partial_\varepsilon(t_\varepsilon,a_\varepsilon)\bigr).
\]
The derivative in $\varepsilon$ of the point over a fixed $q'$ is
$\xi+D\Phi_0\,\partial_\varepsilon(t_\varepsilon,a_\varepsilon)$; it has no components along
$q$, so $\lambda$ vanishes on it. Hence
$\partial_\varepsilon\alpha_\varepsilon=\partial_\varepsilon\mathcal S_\varepsilon-\lambda(\xi)$,
and \eqref{eq:variation} gives the first formula. The second one follows by
differentiation.
\end{proof}

For a leaf which is determined by its behaviour in the future, such as a stable manifold,
the same formulas hold with the opposite sign and with the integral of $W$ over the future
part of the orbit; this is the lemma for the reversed time.

\section{The model of two active angles}\label{sec:active}

\subsection{The model}\label{ss:active-model}
Let $(x,z)\in\T^2$ be angles and $(I,J)\in\R^2$ the conjugate momenta. The \emph{model of two
active angles} is the Hamiltonian system on $\T^2\times\R^2$ with the Hamiltonian
\begin{equation}\label{eq:active-H}
 \mathsf H=\tfrac A2\,(I+bJ)^2+\tfrac D2\,J^2+V(x)+\eta\,Z(z)+\Psi(x,z),\qquad
 Z(z)=\sign(D)\,\cos(2\pi z),
\end{equation}
where:
\begin{enumerate}[label=\textup{(A\arabic*)},leftmargin=*]
\item\label{A1} $A>0$, $D\ne0$, $0<|b|<\frac18$, and the number $C=D+Ab^2$ has the sign of
$D$;
\item\label{A2} $V$ is a real-analytic function on $\T$ with $V(0)=0$, $V(x)<0$ for
$x\ne0$ and $V''(0)<0$;
\item\label{A3} $\eta>0$, and $\Psi$ is a real trigonometric polynomial on $\T^2$.
\end{enumerate}
The kinetic part is the quadratic form $A(I+bJ)^2+DJ^2$ with the coefficients $A$, $Ab$,
$C$; thus \ref{A1} is the node condition \eqref{eq:node} for a form normalized by $A>0$. The
first pair $(x,I)$ is the \emph{senior} one: its potential $V$ does not contain a small
factor. The number $\eta$ is the \emph{strength} of the junior pair, and $\Psi$ is the
\emph{correction}, which will be small and will be chosen last. The equations of motion are
\[
 \dot x=A\,(I+bJ),\qquad\dot z=b\,\dot x+DJ,\qquad\dot I=-V'(x)-\partial_x\Psi,\qquad
 \dot J=-\eta Z'(z)-\partial_z\Psi .
\]
For $\eta=0$, $\Psi=0$ the momentum $J$ is constant, the pair $(x,I+bJ)$ is a pendulum with
the Hamiltonian $\frac A2(I+bJ)^2+V(x)$, whose value we denote by $e$, and
$\mathcal E=e+\frac D2J^2$. We are interested in the motions with $e>0$, in which $x$
rotates, and in their limit $e\to0$, in which the first pair approaches the saddle
$x=0$, $I+bJ=0$ of the pendulum, the \emph{old saddle}.

We use the following terms. A \emph{cycle} is a periodic orbit; it is \emph{simple} if the
period which is attributed to it in the statements is its minimal period, which is the case
if it crosses a section of the flow only once in this time; its \emph{winding} is its
homology class in $\T^2$, a pair of integers. A cycle is \emph{hyperbolic in its level} if the return map of a local section of
the flow in the level $\{\mathsf H=\mathcal E\}$ has two real multipliers different from
$\pm1$; then its stable and unstable manifolds in the level are two-dimensional. An orbit
which is asymptotic to a cycle $\gamma_1$ in the past and to a cycle $\gamma_2$ of the same
level in the future is a \emph{connection from $\gamma_1$ to $\gamma_2$}, and a
\emph{homoclinic orbit} of $\gamma_1$ if $\gamma_2=\gamma_1$; it is \emph{transverse in the
level} if the unstable manifold of $\gamma_1$ and the stable manifold of $\gamma_2$ are
transverse along it as submanifolds of the level. A family of cycles $\gamma(\mathcal E)$,
depending analytically on the level $\mathcal E$ in an interval, has a period
$\mathcal T(\mathcal E)$, and we say that the family \emph{has a twist} if
$d\mathcal T/d\mathcal E\ne0$.

The model will also be considered on a finite covering of the torus. Let
$\Lambda\subset\Z^2$ be a lattice of index $N$ such that each of the two coordinate
projections of $\Lambda$ is $\Z$. The function \eqref{eq:active-H} defines a Hamiltonian
system on $(\R^2/\Lambda)\times\R^2$, which covers the system on $\T^2\times\R^2$ with $N$
sheets. This is the situation of Section~\ref{ss:turn-active}, where the angles of the model
are $e\cdot y$ and $e'\cdot y$ with primitive vectors $e,e'$.

\subsection{The statement}\label{ss:active-statement}

\begin{theorem}[two active angles]\label{thm:active}
Let $A,b,D,V$ satisfy \ref{A1}, \ref{A2}. There is $\eta_0>0$ with the following property.
For every $\eta\in(0,\eta_0]$ there is $e_0>0$, and for every $e_{\mathrm{cut}}\ge e_0$
there are a finite set\/ $\mathsf S_\Psi\subset\Z^2$ and a number $\varrho_\Psi>0$ such that
for almost every real trigonometric polynomial $\Psi$ with the spectrum in\/
$\mathsf S_\Psi$ and with coefficients less than $\varrho_\Psi$ in absolute value, and for
each of the two signs $\sigma=\pm1$, the system \eqref{eq:active-H} has the following
orbits.
\begin{enumerate}[label=\textup{(\roman*)},leftmargin=*]
\item \emph{Rotations.} If $D>0$, there is an analytic family of cycles
$\gamma^\sigma(\mathcal E)$, $\mathcal E_P\le\mathcal E\le\mathcal E_{\mathrm{cut}}$. If
$D<0$, there are two analytic families: $\gamma^\sigma_{\mathrm{in}}(\mathcal E)$,
$\mathcal E_t\le\mathcal E\le\mathcal E_P$, and $\gamma^\sigma_{\mathrm{out}}(\mathcal E)$,
$\mathcal E_t\le\mathcal E\le\mathcal E_{\mathrm{cut}}$, where
$\mathcal E_t<\mathcal E_P<0$. Each of these cycles lies in the level $\mathcal E$, is
simple, has the winding $(\sigma,0)$, is hyperbolic in its level with positive multipliers,
and has a homoclinic orbit which is transverse in the level. Each family has a twist.
\item \emph{The turn.} If $D<0$, there are levels $\mathcal E',\mathcal E''$ in
$(\mathcal E_t,\mathcal E_P)$ such that there are a connection from
$\gamma^\sigma_{\mathrm{in}}(\mathcal E')$ to $\gamma^\sigma_{\mathrm{out}}(\mathcal E')$ and
a connection from $\gamma^\sigma_{\mathrm{out}}(\mathcal E'')$ to
$\gamma^\sigma_{\mathrm{in}}(\mathcal E'')$, both transverse in the level.
\item \emph{The old saddle.} Let $P^\sigma$ be the cycle of the level $\mathcal E_P$ in the
family $\gamma^\sigma$, respectively $\gamma^\sigma_{\mathrm{in}}$. In the same level there
is a simple cycle $C_s^\sigma$ with the winding $(0,-\sigma\sign b)$, hyperbolic in its level
with positive multipliers and belonging to an analytic family of such cycles with a twist,
and there are a connection from $P^\sigma$ to $C_s^\sigma$ and a connection from $C_s^\sigma$ to
$P^\sigma$, both transverse in the level. On $C_s^\sigma$
\begin{equation}\label{eq:active-saddle-end}
 |x|+|I+bJ|\le c_1\,r_c^2,\qquad\Bigl|J+\frac{\sigma b}{D}\,r_c\Bigr|\le\tfrac1{10}\,
 \frac{|b|}{|D|}\,r_c,
\end{equation}
where $x$ is taken in $(-\frac12,\frac12)$ and $r_c=r_c(\eta)>0$ is the root of the
equation \eqref{eq:rc} below; $r_c(\eta)\to0$ as $\eta\to0$.
\item \emph{The far end.} The cycle of the level $\mathcal E_{\mathrm{cut}}$ is a graph over
the angle $x$, on which
\begin{equation}\label{eq:active-far-end}
 |z|+|\partial_xz|\le\frac{c_1}{e_{\mathrm{cut}}},\qquad
 \Bigl|I-\sigma\sqrt{\tfrac{2e_{\mathrm{cut}}}A}\,\frac CD\Bigr|
 +\Bigl|J+\frac{Ab}{C}\,I\Bigr|\le\frac{c_1}{\sqrt{e_{\mathrm{cut}}}} ,
\end{equation}
with the derivatives with respect to $x$ of the two expressions on the left of the second
inequality bounded by the same quantity.
\end{enumerate}
The constant $c_1$ depends only on $A,b,D,V$. The assertions remain true if the set\/
$\mathsf S_\Psi$ is replaced by a larger finite set and $\varrho_\Psi$ is decreased
accordingly.
\end{theorem}

The numbers $\mathcal E_P$, $\mathcal E_t$ and $\mathcal E_{\mathrm{cut}}$ depend on
$\eta$, $e_{\mathrm{cut}}$ and $\Psi$, and the level $\mathcal E_P$, as well as the levels of
the connections, depends also on $\sigma$ unless $V$ is even; we do not indicate this
dependence. These numbers are described in the course of the proof:
$\mathcal E_{\mathrm{cut}}$ is the level of the rotation with the energy $e_{\mathrm{cut}}$
of the pendulum, $\mathcal E_P$ is of order $r_c^2$, and $\mathcal E_t$ exceeds the minimal
level of the unperturbed rotations by a quantity of order $\eta^{2/3}$. The order of the
choices is essential: the data of the model, then a small strength $\eta$, then an
arbitrarily far cut, and only then a correction $\Psi$, which may be arbitrarily small. No
orbit of the model is claimed to pass along a whole family: a connection lies in one level,
and the levels of different connections are different. The passage from level to level takes
place only in the original system, where the model describes an average over the turn of the
clock \textup{(}Part~VI\textup{)}.

The two families of the case $D<0$ are the two parts of one family of the unperturbed
system, on which the level has a minimum; instead of a continuation through the minimum we
get the connections of\/ \textup{(ii)}. The conclusions are stable with respect to small
perturbations and lift to the coverings; this is stated in Section~\ref{ss:active-lift},
where the proof of the theorem is completed. The multipliers of all the cycles of the
theorem, and of their lifts, are positive; in particular none of them is a negative real
number, as is required for the coordinates near a family of cycles in
Section~\ref{ss:ring-family}. The present section deals with the rotations
which are not too close to the old saddle; Section~\ref{sec:longpass} treats the remaining
ones and the connections with $C_s^\sigma$, and Section~\ref{sec:correction} the choice of the
correction.

\subsection{The unperturbed rotations}\label{ss:active-branches}
For $e>0$ let
\[
 T(e)=\int_0^1\frac{dx}{\sqrt{2A\,(e-V(x))}},\qquad\Theta(e)=-\frac{T'(e)}{T(e)^3} .
\]
$T(e)$ is the time in which the pendulum with the energy $e$ makes one turn.

\begin{lemma}\label{lem:pendulum}
The functions $T$ and $\Theta$ are analytic and positive, $T'<0$, $\Theta'<0$,
\[
 T(e)\to\infty,\quad\Theta(e)\to+\infty\quad(e\to0),\qquad
 T(e)\sqrt{2Ae}\to1,\quad\Theta(e)\to A\quad(e\to\infty).
\]
\end{lemma}

\begin{proof}
Let $m_j(e)=\int_0^1(e-V)^{-j/2}dx$. Then $m_j'=-\frac j2m_{j+2}$,
\[
 T=\frac{m_1}{\sqrt{2A}},\qquad T'=-\frac{m_3}{2\sqrt{2A}}<0,\qquad
 \Theta=\frac{A\,m_3}{m_1^3},\qquad
 \Theta'=-\frac{3A\,(m_1m_5-m_3^2)}{2\,m_1^4}<0 ,
\]
because $m_3^2<m_1m_5$ by the Cauchy inequality, which is strict since $V$ is not constant.
For $e\to\infty$ we have $m_j\sim e^{-j/2}$. For $e\to0$ we use that $-V(x)$ is comparable
with the square of the distance from $x$ to the integers: then $m_1$ is comparable with
$|\log e|$ and $m_3$ with $e^{-1}$.
\end{proof}

For $\eta=0$, $\Psi=0$ and $e>0$ the angle $z$ moves according to
$z(t)=z(0)+b\,(x(t)-x(0))+DJt$. Let $\sigma=\pm1$ be the direction of the rotation of $x$.
During one turn $z$ increases by
\begin{equation}\label{eq:varpi}
 \varpi(\mathcal E,J)=\sigma b+DJ\,T\bigl(\mathcal E-\tfrac D2J^2\bigr),
\end{equation}
which depends on $\sigma$. The turns after which $z$ returns to its value are given by
\begin{equation}\label{eq:branch}
 J=J_0(e)=-\frac{\sigma b}{D\,T(e)},\qquad
 \mathcal E=\mathcal E_0(e)=e+\frac{b^2}{2D\,T(e)^2} .
\end{equation}
They form the \emph{branch} of the unperturbed rotations with the winding $(\sigma,0)$,
parametrized by $e>0$; each of them is a cycle for every initial value of $z$.

\begin{lemma}[the branch]\label{lem:branch}
\begin{enumerate}[label=\textup{(\alph*)},leftmargin=*]
\item $\mathcal E_0'=1+b^2\Theta/D$, and at the points \eqref{eq:branch}
\[
 \partial_J\varpi=D\,T(e)\,\mathcal E_0'(e),\qquad
 \partial_{\mathcal E}\varpi=-\frac{\sigma b\,T'(e)}{T(e)} .
\]
\item If $D>0$, then $\mathcal E_0'>1$, and $\mathcal E_0$ maps $(0,\infty)$ onto itself.
\item If $D<0$, there is a unique point $e_*>0$ with $\mathcal E_0'(e_*)=0$; moreover
$\mathcal E_0''(e_*)>0$, the function $\mathcal E_0$ decreases on $(0,e_*]$ from $0$ to
$\mathcal E_*=\mathcal E_0(e_*)<0$ and increases on $[e_*,\infty)$ to $+\infty$, and
$\mathcal E_0'\to C/D$ as $e\to\infty$. At the corresponding point of the branch, with
$J_*=J_0(e_*)$ and $T_*=T(e_*)$,
\begin{equation}\label{eq:turn-coefficients}
 \partial_J\varpi=0,\qquad a_*:=\partial_{\mathcal E}\varpi=-\frac{\sigma b\,T'(e_*)}{T_*}\ne0,
 \qquad\partial_J^2\varpi=-2a_*c_*,\qquad
 c_*:=\frac{\mathcal E_0''(e_*)}{2\,J_0'(e_*)^2}>0 .
\end{equation}
\end{enumerate}
\end{lemma}

\begin{proof}
(a) The first formula follows from the definition of\/ $\Theta$. By \eqref{eq:varpi},
$\partial_J\varpi=DT-D^2J^2T'$ and $\partial_{\mathcal E}\varpi=DJT'$; on the branch
$D^2J^2=b^2/T^2$, which gives $\partial_J\varpi=DT\,(1-b^2T'/(DT^3))$.

(b), (c) By Lemma~\ref{lem:pendulum}, $\Theta$ decreases from $+\infty$ to $A$. Hence for
$D>0$ we have $\mathcal E_0'>1$, and for $D<0$ the function $\mathcal E_0'$ increases from
$-\infty$ to $1+Ab^2/D=C/D$, which is positive by \ref{A1}. Since $T\to\infty$ as $e\to0$,
$\mathcal E_0(e)\to0$. Differentiating the identity $\varpi(\mathcal E_0(e),J_0(e))=0$ once
and twice at $e=e_*$, where $\mathcal E_0'=0$ and $J_0'\ne0$, we get $\partial_J\varpi=0$ and
$\partial_J^2\varpi\,(J_0')^2+\partial_{\mathcal E}\varpi\,\mathcal E_0''=0$.
\end{proof}

In the case $D<0$ the point $e_*$ is called the \emph{turning point} of the branch; the
values $e<e_*$ form its \emph{inner part} and the values $e>e_*$ its \emph{outer part}. For
$D>0$ we put $e_*=0$, so that the whole branch is its outer part
\textup{(}Figure~\ref{fig:active-branch}\textup{)}.

\input{figures/fig-active-branch}

\subsection{The return map}\label{ss:active-return}
We fix $\sigma$. Let\/ $\mathsf K$ be a compact subset of the set of the pairs
$(\mathcal E,J)$ with $\mathcal E-\frac D2J^2>0$. If $\eta$ and $\Psi$ are small enough,
then for $(\mathcal E,J)\in\mathsf K$ and $z\in\T$ the orbit of the level $\mathcal E$ which
starts at the point with $x=0$ and the given $(z,J)$ in the direction $\sigma\dot x>0$ keeps
this direction until $x$ makes one turn. Its values of $(z,J)$ at the end of the turn define
the \emph{return map}
\[
 \mathcal P=\mathcal P^\sigma_{\mathcal E}:(z,J)\longmapsto(z',J').
\]
It is analytic in $(z,J,\mathcal E,\eta)$ and in the coefficients of\/ $\Psi$, as long as the
spectrum of\/ $\Psi$ is contained in a fixed finite set. For $(\mathcal E,J)$ as above let
$x_e(t)$, $0\le t\le T(e)$, be the turn of the pendulum with the energy
$e=\mathcal E-\frac D2J^2$ which starts at $x_e(0)=0$ in the direction $\sigma$, and let
\begin{equation}\label{eq:Z-int}
 \mathcal Z(z;\mathcal E,J)=\int_0^{T(e)}Z\bigl(z+b\,x_e(t)+DJt\bigr)\,dt ,\qquad
 \bar Z_e(z)=\frac1{T(e)}\int_0^{T(e)}Z\Bigl(z+b\,\bigl(x_e(t)-\tfrac{\sigma t}{T(e)}\bigr)
 \Bigr)\,dt .
\end{equation}
Thus $\mathcal Z$ is the integral of $Z$ along the unperturbed turn, and on the branch
\eqref{eq:branch} we have $\mathcal Z=T(e)\,\bar Z_e$.

\begin{lemma}[return map]\label{lem:return}
\begin{enumerate}[label=\textup{(\alph*)},leftmargin=*]
\item The return map is exact: $J'dz'-J\,dz=dS$, where $S(z,J)$ is the integral of
$I\,dx+J\,dz$ along the turn; $S$ is an analytic function of $z\in\T$, $J$ and the
parameters.
\item For\/ $\Psi=0$
\[
 z'=z+\varpi(\mathcal E,J)+\eta\,a_1,\qquad J'=J+\eta\,a_2,
\]
where $a_1,a_2$ are analytic functions of $(z,J,\mathcal E,\eta)$,
$z\in\T$, $(\mathcal E,J)\in\mathsf K$, $0\le\eta\le\eta_1$, and
$a_2=-\partial_z\mathcal Z(z;\mathcal E,J)$ for $\eta=0$. The time of the turn is
$T(e)+\eta\,a_3$ with a function $a_3$ of the same kind.
\item $\bar Z_e(z)=\sign(D)\,\rho_e\cos\bigl(2\pi(z-\vartheta_e)\bigr)$, where
$\rho_e\ge\cos(2\pi b)>\frac1{\sqrt2}$, $|\vartheta_e|\le|b|$, and $\rho_e$,
$\vartheta_e$ are analytic in $e>0$.
\end{enumerate}
\end{lemma}

\begin{proof}
(a) For a family of orbit segments of one level, the differential of the integral of the
form $I\,dx+J\,dz$ is equal to the difference of the values of this form at the ends; here
$dx=0$ at both ends.

(b) For $\eta=0$ the map is $(z,J)\mapsto(z+\varpi,J)$. The section is transversal to the
flow, so the map and the time of the turn are analytic, and $J'-J$ is the integral of
$-\eta Z'(z(t))$ over the turn; for $\eta\to0$ the orbit tends to the unperturbed one,
$z(t)=z+b\,x_e(t)+DJt$.

(c) Since $Z$ is a harmonic, $\bar Z_e(z)=\sign(D)\re\bigl(e^{2\pi iz}\,\mathsf m_e\bigr)$,
where $\mathsf m_e$ is the mean value over the turn of the function
$\exp\bigl(2\pi ib\,(x_e(t)-\sigma t/T)\bigr)$. Both $x_e(t)$ and $\sigma t/T$ lie between
$0$ and $\sigma$, so the argument of this exponential does not exceed $2\pi|b|<\pi/4$ in
absolute value. Hence $\re\mathsf m_e\ge\cos(2\pi b)$ and $|\arg\mathsf m_e|\le2\pi|b|$.
\end{proof}

\subsection{Regular rotations}\label{ss:active-regular}
Let\/ $\mathsf K_e\subset(0,\infty)$ be a compact set which does not contain the turning
point. On it $\partial_J\varpi=DT\mathcal E_0'\ne0$ along the branch. For $e\in\mathsf K_e$
let $z_0(e)$ be the critical point of the harmonic $\bar Z_e$ at which
\begin{equation}\label{eq:choice-of-extremum}
 D\,\mathcal E_0'(e)\,\bar Z_e''(z_0(e))<0 ,
\end{equation}
that is, $z_0=\vartheta_e$ on the outer part of the branch and $z_0=\vartheta_e+\frac12$ on
the inner part.

\begin{proposition}[regular rotations]\label{prop:regular}
There are $\eta_1>0$ and $\psi_1>0$ such that for $e\in\mathsf K_e$, $0<\eta\le\eta_1$ and
for\/ $\Psi$ with a spectrum in a given finite set and with coefficients at most
$\psi_1\eta$ in absolute value the following holds.
\begin{enumerate}[label=\textup{(\alph*)},leftmargin=*]
\item The map $\mathcal P^\sigma_{\mathcal E}$ with $\mathcal E=\mathcal E_0(e)$ has a
fixed point $(z_c,J_c)$, which is analytic in $e$, $\eta$ and the coefficients of\/ $\Psi$
divided by $\eta$, tends to $(z_0(e),J_0(e))$ as $\eta$ and the coefficients of\/ $\Psi/\eta$
tend to zero, and is the only fixed point in a neighbourhood of this point whose size does
not depend on $\eta$.
\item The corresponding orbit $\gamma^\sigma(e)$ is a simple cycle with the winding
$(\sigma,0)$, hyperbolic in its level with positive multipliers.
\item Its period is $T(e)+O(\eta)$, with the derivatives in $e$. Consequently, as a family
parametrized by the level, it has a twist: $d\mathcal T/d\mathcal E=T'(e)/\mathcal E_0'(e)
+O(\eta)\ne0$.
\end{enumerate}
\end{proposition}

\begin{proof}
We write $\Psi=\eta\,\Psi_1$; then the coefficients of\/ $\Psi_1$ are bounded by $\psi_1$,
and Lemma~\ref{lem:return}(b) holds with functions $a_i$ which depend analytically also on
these coefficients, the value of $a_2$ at $\eta=0$ being the derivative in $z$ of the
integral of\/ $-(Z+\Psi_1)$ along the unperturbed turn. A fixed point is a solution of
$\varpi+\eta a_1=0$, $a_2=0$. For $\eta=0$, $\Psi_1=0$ and $\mathcal E=\mathcal E_0(e)$ the
solutions are $J=J_0(e)$, $\bar Z_e'(z)=0$, and at the solution $(z_0(e),J_0(e))$ the
Jacobian of the two functions with respect to $(z,J)$ is
$\partial_J\varpi\cdot T\bar Z_e''\ne0$. The implicit function theorem gives (a) for small
$\eta$ and $\psi_1$.

(b) The determinant of the derivative of $\mathcal P-\id$ at the fixed point is
$\eta\,\partial_J\varpi\,T\bar Z_e''+O(\eta(\eta+\psi_1))$, which is negative by
\eqref{eq:choice-of-extremum}. Since $\mathcal P$ preserves the area, this determinant is
equal to $2-\operatorname{tr}D\mathcal P$. Hence the trace is greater than two, and the
multipliers are positive and different from one. The orbit crosses the section $\{x=0\}$
once in a period and $x$ is monotone on it, so the cycle is simple; the angle $z$ returns to
its value on the lift.

(c) The period is the time of the turn at the fixed point, and along the family
$e=\mathcal E-\frac D2J_c^2$ differs from the inverse function of\/ $\mathcal E_0$ by
$O(\eta)$.
\end{proof}

By the uniqueness in (a), the cycles obtained for two compact sets coincide on their
intersection. We shall keep the notation $\gamma^\sigma(e)$ for all the cycles constructed
below as continuations of these ones; the number $e$ is a label, and the level of
$\gamma^\sigma(e)$ is $\mathcal E_0(e)$ as long as the contrary is not said.

\subsection{Homoclinic loops of the regular rotations}\label{ss:active-loops}
In the situation of Proposition~\ref{prop:regular} we put $J=J_c+\sqrt\eta\,p$. By
Lemma~\ref{lem:return}, in the variables $(z,p)$ the return map of the level
$\mathcal E_0(e)$ is
\begin{equation}\label{eq:regular-step}
 \mathcal P=\id+\sqrt\eta\,X_e+O(\eta),\qquad
 X_e=\bigl(\kappa_e\,p,\ -T(e)\,\bar Z_e'(z)\bigr),\qquad\kappa_e=D\,T(e)\,\mathcal E_0'(e),
\end{equation}
where the remainder is bounded by $C_k\,(\eta+\psi_1\sqrt\eta)$ in every $C^k$ on the
compact sets of $(z,p)$, uniformly in $e\in\mathsf K_e$. The field $X_e$ is the Hamiltonian
field of the pendulum $\frac12\kappa_ep^2+T\bar Z_e(z)$, with the saddle $(z_0(e),0)$ and
with two separatrices, each of which makes one turn in $z$. By Lemma~\ref{lem:return}(a)
the map \eqref{eq:regular-step} is exact with respect to the form $p\,dz$: the function
$(S-J_c\cdot(z'-z))/\sqrt\eta$, where $z'-z$ is the increment on the lift, is a primitive.

Let $\Gamma_e$ be the separatrix of the pendulum on which $\kappa_ep>0$, so that $z$
increases along it, and let\/ $\mathsf I_e=[z_0(e)+\frac14,z_0(e)+\frac34]$. Over a
neighbourhood of this interval $\Gamma_e$ is the graph of a function which is bounded away
from zero.

\begin{proposition}[loops of the regular rotations]\label{prop:regular-loops}
After decreasing $\eta_1$ and $\psi_1$, for $e\in\mathsf K_e$, $0<\eta\le\eta_1$ and\/ $\Psi$
as in Proposition~\textup{\ref{prop:regular}} the unstable and the stable curve of the fixed
point $(z_c,0)$ of the map \eqref{eq:regular-step} have arcs $\Gamma_u,\Gamma_s$ which begin
at this point, at its two images on the lift of the cylinder, and are graphs
$p=f_u(z)$, $p=f_s(z)$ over a neighbourhood of\/ $\mathsf I_e$, such that:
\begin{enumerate}[label=\textup{(\alph*)},leftmargin=*]
\item $f_u$ and $f_s$ tend to the function whose graph is $\Gamma_e$ in $C^2$ as
$\eta\to0$ and $\psi_1\to0$, uniformly in $e$; they are of class $C^k$, for every $k$, in
$z$, $e$ and the coefficients of\/ $\Psi$;
\item the conclusions of Lemma~\textup{\ref{lem:splitting}} hold for the window\/
$\mathsf I_e$ and the splitting function $d=f_u-f_s$: every interval
$[q,Q_u(q)]\subset\mathsf I_e$ contains a zero of $d$, and if there is no point of\/
$\mathsf I_e$ at which $d=d'=d''=0$, then $d$ has a simple zero in $\mathsf I_e$.
\end{enumerate}
A simple zero of $d$ is a point of a homoclinic orbit of the cycle $\gamma^\sigma(e)$ which
is transverse in the level.
\end{proposition}

\begin{proof}
The field $X_e$ and the saddle depend analytically on $e\in\mathsf K_e$. Let $T_1$ be a time
in which the flow of $X_e$ carries a point of the local unstable separatrix of the saddle
along $\Gamma_e$ beyond the point over $z_0(e)+\frac78$, for all $e$. By
Proposition~\ref{prop:saddle-step}, applied with the step $\varsigma=\sqrt\eta$ and with
Remark~\ref{rem:saddle-step}(2) for the dependence on $\psi_1$, the image of the local
unstable curve of the fixed point under $\lfloor T_1/\varsigma\rfloor$ steps converges to the
corresponding arc of\/ $\Gamma_e$ with the derivatives. The stable curve is treated in the
same way with the inverse map. This gives the arcs and (a); the smoothness in the
parameters holds by Proposition~\ref{prop:saddle-step}(b), since the powers of the map
depend analytically on them. By Remark~\ref{rem:saddle-step}(1) all the points of these
arcs which are needed are admissible in the sense of Section~\ref{ss:exact}.

(b) We apply Lemma~\ref{lem:splitting} with a neighbourhood of\/ $\mathsf I_e$ over which the
two arcs are graphs in the role of\/ $\mathsf I$ and with $\mathsf I'=\mathsf I_e$; the
hypothesis of Lemma~\ref{lem:area} holds for every $q\in\mathsf I_e$, because a step moves
the points by $O(\sqrt\eta)$. On the window the first component of $X_e$ is $\kappa_ep$, which
is bounded away from zero on $\Gamma_e$. Hence $c_1\ge c\sqrt\eta$, $C_3\le C\sqrt\eta$, while
$\sup|d|\to0$ and $M_1\to1$ by (a). Thus \eqref{eq:splitting-small} holds for small $\eta$ and
$\psi_1$, and Lemma~\ref{lem:splitting}(a) gives the first assertion of (b). For the second
one let $q$ be the midpoint of\/ $\mathsf I_e$. By Lemma~\ref{lem:splitting}(a) there is a zero
$q_0$ of $d$ between $q$ and $Q_u(q)$; the closed interval between $q_0$ and $Q_u(q_0)$ lies
in $\mathsf I_e$, again because a step moves the points by $O(\sqrt\eta)$, and by
Lemma~\ref{lem:splitting}(b) the integral of $d$ over it vanishes. If no point of\/
$\mathsf I_e$ satisfies $d=d'=d''=0$, the zeros of $d$ in $\mathsf I_e$ are isolated and of
order at most two, so, as in the proof of Lemma~\ref{lem:splitting}(c), $d$ changes its sign
in this interval at a simple zero.

The last assertion holds because the map \eqref{eq:regular-step} is the return map of a
section of the flow in the level, written in a coordinate proportional to $J$.
\end{proof}

\subsection{The turning point}\label{ss:active-turn}
In this subsection $D<0$. Near the turning point the cycles of the two parts of the branch
approach each other, and the hyperbolicity given by Proposition~\ref{prop:regular}
deteriorates, because $\partial_J\varpi$ vanishes at the turning point. We use the notation
\eqref{eq:turn-coefficients}, write $\bar Z_*=\bar Z_{e_*}$, and put
\[
 u=\eta^{1/3},\qquad\tau=\sqrt{\mathcal E-\mathcal E_*}\qquad\text{for }
 \mathcal E\ge\mathcal E_* .
\]
The correction is taken in the form $\Psi=\eta\Psi_1$ with coefficients of\/ $\Psi_1$ at
most $\psi_1$, as above.

\subsubsection*{The central zone}
Let $\mathcal E=\mathcal E_*+u^2\ell$ and $J=J_*+u\,p$. By Lemma~\ref{lem:return}(b) and
\eqref{eq:turn-coefficients}, on every compact set of $(z,p,\ell)$ the return map is
\begin{equation}\label{eq:turn-step}
 \mathcal P=\id+u^2\,X_\ell+O\bigl(u^2(u+\psi_1)\bigr),\qquad
 X_\ell=\bigl(a_*(\ell-c_*p^2),\ -T_*\bar Z_*'(z)\bigr),
\end{equation}
in every $C^k$, together with the derivatives in $\ell$. Indeed,
$z'-z=\varpi(\mathcal E_*+u^2\ell,J_*+up)+O(\eta)=u^2(a_*\ell+\frac12\partial_J^2\varpi\,p^2)
+O(u^3)$ and $p'-p=(\eta/u)\,a_2$, where $\eta/u=u^2$. The field $X_\ell$ is the
Hamiltonian field of the function
\begin{equation}\label{eq:turn-G}
 \mathcal G_\ell(z,p)=a_*\bigl(\ell\,p-\tfrac{c_*}3\,p^3\bigr)+T_*\,\bar Z_*(z) .
\end{equation}
By Lemma~\ref{lem:return}(c), $T_*\bar Z_*(z)=-\mathsf M\cos(2\pi(z-\vartheta_*))$ with
$\mathsf M>0$. Replacing $z$ by $z-\vartheta_*-\frac12$ if $a_*>0$, and by $z-\vartheta_*$
and the time by its opposite if $a_*<0$, we bring the function to the form
\begin{equation}\label{eq:turn-G-normal}
 \mathcal G_\ell=|a_*|\bigl(\ell\,p-\tfrac{c_*}3\,p^3\bigr)+\mathsf M\cos(2\pi z).
\end{equation}
In the case $a_*<0$ the map \eqref{eq:turn-step} is thereby replaced by its inverse, which
exchanges the stable and the unstable curves of its fixed points; the statements below are
symmetric with respect to this exchange, and we do not distinguish the two cases any more.

\begin{lemma}[the limit system at the turn]\label{lem:turn-limit}
Let $\ell>0$ and $\mathsf d_\ell=\sqrt{\ell/c_*}$. The system of the Hamiltonian
\eqref{eq:turn-G-normal} on the cylinder has exactly two saddles,
\[
 O_-(\ell)=(0,-\mathsf d_\ell),\qquad O_+(\ell)=(\tfrac12,\mathsf d_\ell),\qquad
 \mathcal G_\ell(O_\mp)=\pm\bigl(\mathsf M-\tfrac23\,|a_*|\,\ell\,\mathsf d_\ell\bigr).
\]
Let $\ell_0$ be the number for which $\frac23|a_*|\ell_0\mathsf d_{\ell_0}=\mathsf M$. For
$\ell=\ell_0$ the level $\{\mathcal G_{\ell_0}=0\}$ contains an orbit which goes from $O_-$
to $O_+$ over the interval $0<z<\frac12$, and an orbit which goes from $O_+$ to $O_-$ over
$\frac12<z<1$; on both of them $|p|<\mathsf d_{\ell_0}$ and
$\dot z=\partial_p\mathcal G_{\ell_0}>0$. Let\/ $\mathsf I_1\subset(0,\frac12)$ and\/
$\mathsf I_2\subset(\frac12,1)$ be compact intervals. For $\ell$ close to $\ell_0$ the
unstable curve of $O_-(\ell)$ and the stable curve of $O_+(\ell)$ contain graphs
$p=p^u_-(z,\ell)$, $p=p^s_+(z,\ell)$ over\/ $\mathsf I_1$, the unstable curve of $O_+(\ell)$
and the stable curve of $O_-(\ell)$ contain graphs $p=p^u_+(z,\ell)$, $p=p^s_-(z,\ell)$
over\/ $\mathsf I_2$, and at $\ell=\ell_0$
\[
 \partial_\ell\,(p^u_--p^s_+)=-\frac{2|a_*|\,\mathsf d_{\ell_0}}{\partial_p\mathcal G_{\ell_0}}<0
 \quad\text{on }\mathsf I_1,\qquad
 \partial_\ell\,(p^u_+-p^s_-)=\frac{2|a_*|\,\mathsf d_{\ell_0}}{\partial_p\mathcal G_{\ell_0}}>0
 \quad\text{on }\mathsf I_2 .
\]
\end{lemma}

\input{figures/fig-turn-limit}

\begin{proof}
The equilibria are the points with $p=\pm\mathsf d_\ell$, $z\in\{0,\frac12\}$. The Hessian
at such a point is diagonal, with the entries $-4\pi^2\mathsf M\cos2\pi z$ and
$-2|a_*|c_*p$; it is indefinite exactly at the two indicated points. The values are computed directly. The function
$p\mapsto|a_*|(\ell_0p-\frac{c_*}3p^3)$ increases on $[-\mathsf d_{\ell_0},\mathsf
d_{\ell_0}]$ from $-\mathsf M$ to $\mathsf M$; hence for every $z$ the equation
$\mathcal G_{\ell_0}(z,p)=0$ has exactly one solution in this interval, equal to
$-\mathsf d_{\ell_0}$ for $z=0$ and to $\mathsf d_{\ell_0}$ for $z=\frac12$, and
$\partial_p\mathcal G_{\ell_0}>0$ at the other points. This is a closed curve through the
two saddles, which consists of them and of two orbits on which $z$ increases
\textup{(}Figure~\ref{fig:turn-limit}(a)\textup{)}. For $\ell$
close to $\ell_0$ the invariant curves of the saddles are given over the windows by the
equations $\mathcal G_\ell(z,p)=\mathcal G_\ell(O_\mp(\ell))$. Differentiating in $\ell$ and
subtracting, we see that the term $\partial_\ell\mathcal G_\ell$ cancels, and
$\frac d{d\ell}\mathcal G_\ell(O_\mp(\ell))=\mp|a_*|\,\mathsf d_\ell$.
\end{proof}

We fix numbers $0<\ell_-<\ell_0<\ell_+$ and windows\/ $\mathsf I_1,\mathsf I_2$.

\begin{proposition}[the connections at the turn]\label{prop:turn-links}
There are $\eta_1,\psi_1>0$ and $\epsilon_\ell>0$ such that for $0<\eta\le\eta_1$ and\/
$\Psi_1$ as above the following holds.
\begin{enumerate}[label=\textup{(\alph*)},leftmargin=*]
\item For $\ell\in[\ell_-,\ell_+]$ the map \eqref{eq:turn-step} has fixed points
$O_\mp(\ell,\eta)$, which tend to the saddles $O_\mp(\ell)$ of the limit system as
$\eta,\psi_1\to0$; they are saddles with positive multipliers.
\item For $|\ell-\ell_0|\le\epsilon_\ell$ the unstable curve of $O_-(\ell,\eta)$ and the
stable curve of $O_+(\ell,\eta)$ contain graphs over\/ $\mathsf I_1$, whose difference
$d_1(q,\ell)$ is of class $C^k$ for every $k$, also in the coefficients of\/ $\Psi_1$, and
satisfies $\partial_\ell d_1<0$, $d_1(q,\ell_0-\epsilon_\ell)>0>d_1(q,\ell_0+\epsilon_\ell)$.
Hence the equation $d_1(q,\ell)=0$ defines a function $\ell=\mathsf L_1(q)$ on\/
$\mathsf I_1$ with values in $(\ell_0-\epsilon_\ell,\ell_0+\epsilon_\ell)$. The same holds
over\/ $\mathsf I_2$ for the unstable curve of $O_+$ and the stable curve of $O_-$, with a
function $d_2$, $\partial_\ell d_2>0$, and a function\/ $\mathsf L_2$.
\item If $q\in\mathsf I_1$ and $\mathsf L_1'(q)\ne0$, then on the level
$\mathcal E=\mathcal E_*+u^2\mathsf L_1(q)$ there is a connection, transverse in the level,
from the cycle of $O_-$ to the cycle of $O_+$. If there is no point $(q,\ell)$ with
$q\in\mathsf I_1$ at which $d_1=\partial_qd_1=\partial_q^2d_1=0$, then such a point $q$
exists. The same holds for\/ $\mathsf I_2$, $d_2$, $\mathsf L_2$ and the connections from
the cycle of $O_+$ to the cycle of $O_-$.
\end{enumerate}
\end{proposition}

\begin{proof}
(a), (b) follow from Proposition~\ref{prop:saddle-step}, applied with the step $u^2$ and the
parameter $\ell$ to the maps \eqref{eq:turn-step}, and from Lemma~\ref{lem:turn-limit}. Since
the expansion \eqref{eq:turn-step} holds together with the derivatives in $\ell$, by
Proposition~\ref{prop:saddle-step}(d) the graphs converge to those of the limit system in
$C^1$ with respect to $(q,\ell)$. The multipliers are positive because the maps are close
to the identity.

(c) The intersection of the two curves at the point over $q$ is transversal if and only if
$\partial_qd_1(q,\ell)\ne0$, and
$\partial_qd_1+\partial_\ell d_1\,\mathsf L_1'=0$ on the graph of\/ $\mathsf L_1$. If\/
$\mathsf L_1'$ vanished identically, then $d_1(q,\ell_1)=0$ for a constant $\ell_1$ and all
$q\in\mathsf I_1$, so that all these points would be zeros of $d_1$ together with its first
two derivatives in $q$.
\end{proof}

\subsubsection*{The transitional zone}
The cycles of the fixed points $O_\mp(\ell,\eta)$ must be identified with the continuations
of the regular cycles of the two parts of the branch, and the loops and the twist must be
followed between the scales $u$ and $1$ of $\tau$. Let $\tau_1>0$ be a small number, and let
$\mathcal E=\mathcal E_*+\tau^2$ with
\begin{equation}\label{eq:turn-range}
 u\sqrt{\ell_-}\le\tau\le\tau_1 .
\end{equation}
We put $J=J_*+\tau Q$ and $\beta=\eta/\tau^2$; in the range \eqref{eq:turn-range} we have
$0<\beta\le u/\ell_-$.

\begin{proposition}[cycles in the transitional zone]\label{prop:turn-cycles}
If\/ $\tau_1$, $\eta_1$ and $\psi_1$ are small enough, then for $0<\eta\le\eta_1$ and $\tau$
in the range \eqref{eq:turn-range} the return map of the level $\mathcal E_*+\tau^2$ has two
fixed points
\[
 J=J_*+\tau\,Q_\pm(\tau,\beta),\qquad z=z_\pm(\tau,\beta),
\]
where $Q_\pm$, $z_\pm$ are analytic functions of $(\tau,\beta)$ in a neighbourhood of the
origin and of the coefficients of\/ $\Psi_1$, $Q_\pm(0,0)=\pm c_*^{-1/2}$, and, for
$\Psi_1=0$, $z_\pm(0,0)$ is the critical point of\/ $\bar Z_*$ with
$a_*\,Q_\pm(0,0)\,\bar Z_*''>0$. These are the
only fixed points for which $(z,Q)$ lies in the $\epsilon$-neighbourhood of the point
$(z_\pm(0,0),Q_\pm(0,0))$, for some $\epsilon>0$ independent of $\eta$ and $\tau$. The
corresponding cycles are simple, have the winding $(\sigma,0)$ and
are hyperbolic in their levels with positive multipliers. Their periods are
\begin{equation}\label{eq:turn-period}
 \mathcal T_\pm=T_*-\tau\,T'(e_*)\,DJ_*\,Q_\pm(0,\beta)+\tau^2\,B_\pm(\tau,\beta)
\end{equation}
with analytic functions $B_\pm$, and for a fixed $\eta$
\begin{equation}\label{eq:turn-twist}
 \frac{d\mathcal T_\pm}{d\mathcal E}=\frac1{2\tau}\Bigl(\mp\frac{T'(e_*)\,DJ_*}{\sqrt{c_*}}
 +O(\tau+\beta)\Bigr)\ne0 .
\end{equation}
For $\tau=u\sqrt\ell$, $\ell\in[\ell_-,\ell_+]$, these are the cycles of the fixed points
$O_\pm(\ell,\eta)$ of Proposition~\textup{\ref{prop:turn-links}}, up to the numbering, and for
$\tau$ in a neighbourhood of\/ $\tau_1$ they are the regular cycles
$\gamma^\sigma(e)$ of Proposition~\textup{\ref{prop:regular}} with the two values of $e$ for
which $\mathcal E_0(e)=\mathcal E_*+\tau^2$.
\end{proposition}

\begin{proof}
By Lemma~\ref{lem:return}(b) and \eqref{eq:turn-coefficients}, with $\eta=\beta\tau^2$,
\[
 \frac{z'-z}{\tau^2}=a_*(1-c_*Q^2)+\tau B_1+\beta B_2,\qquad
 \frac{J'-J}{\eta}=-T_*\bar Z_*'(z)+\tau B_4+\beta B_5,
\]
where $B_i$ are analytic functions of $(z,Q,\tau,\beta)$ and of the coefficients of\/
$\Psi_1$, bounded together with their derivatives; in the second relation the terms with the
coefficients of\/ $\Psi_1$ are included in $B_4$, $B_5$ and in an additional term which is
small with $\psi_1$. For $\tau=\beta=0$, $\Psi_1=0$ the two functions vanish at
$Q=\pm c_*^{-1/2}$, $\bar Z_*'(z)=0$, and their Jacobian with respect to $(z,Q)$ is
$-2a_*c_*Q\,T_*\bar Z_*''$. The implicit function theorem gives the fixed points and their
uniqueness. The determinant of the derivative of $\mathcal P-\id$ with respect to $(z,J)$
is $\tau\eta$ times the Jacobian, so it is negative for the indicated choice of the critical
point; as in Proposition~\ref{prop:regular} this gives the hyperbolicity with positive
multipliers, and the cycles are simple, since they cross the section $\{x=0\}$ once in a
period.

The time of the turn is $T(e)+\eta a_3$, where
$e=\mathcal E-\frac D2J^2=e_*-DJ_*\tau Q+O(\tau^2)$ at the fixed point. This gives
\eqref{eq:turn-period}. For a fixed $\eta$ we have $d\beta/d\tau=-2\beta/\tau$, hence
\[
 \frac{d\mathcal T_\pm}{d\tau}=-T'(e_*)DJ_*\bigl(Q_\pm-2\beta\,\partial_\beta Q_\pm\bigr)(0,\beta)
 +O(\tau),
\]
and $d\mathcal T/d\mathcal E$ is this quantity divided by $2\tau$. Since
$Q_\pm(0,\beta)=\pm c_*^{-1/2}+O(\beta)$, we get \eqref{eq:turn-twist}; recall that
$DJ_*=-\sigma b/T_*\ne0$.

For $\tau=u\sqrt\ell$ we have $J=J_*+u\sqrt\ell\,Q$, so the fixed points have
$p=\sqrt\ell\,Q_\pm\to\pm\mathsf d_\ell$, and they coincide with those of
Proposition~\ref{prop:turn-links} by the uniqueness in Proposition~\ref{prop:saddle-step}(a),
since their angles tend to the same critical points. For a fixed $\tau$
close to $\tau_1$ the two fixed points tend, as $\eta\to0$, to the two points of the branch
on the level $\mathcal E_*+\tau^2$, with the critical points of the corresponding functions
$\bar Z_e$ selected by the same sign condition: the Jacobian above is the limit of
$\tau^{-1}\partial_J\varpi\cdot T\bar Z_e''$. By the uniqueness in
Proposition~\ref{prop:regular}(a) they are the regular cycles.
\end{proof}

Thus each of the two parts of the branch continues, as a family of hyperbolic cycles with a
twist, down to the level $\mathcal E_*+u^2\ell_-$, which is below the levels of the
connections of Proposition~\ref{prop:turn-links}.

For the loops another rescaling is needed, because between the scales $u$ and $1$ the
quadratic and the cubic terms of the kinetic part are comparable. Let $e_\pm(\tau)$ be the
two solutions of\/ $\mathcal E_0(e)=\mathcal E_*+\tau^2$, on the outer and on the inner
part of the branch; the functions $\pm\sqrt{\mathcal E_0(e)-\mathcal E_*}$ are analytic
coordinates near $e_*$, so $e_\pm$ and $J_0^\pm(\tau)=J_0(e_\pm(\tau))$ are analytic in
$\tau$ up to $\tau=0$. We put
\begin{equation}\label{eq:turn-mu}
 \mu=\sqrt{\eta/\tau^3},\qquad\varsigma=\tau^2\mu=\sqrt{\eta\tau},\qquad
 J=J_0^\pm(\tau)+\tau\mu\,p .
\end{equation}
In the range \eqref{eq:turn-range} we have $\mu\le\ell_-^{-3/4}$,
$\tau\mu\le\eta^{1/3}\ell_-^{-1/4}$ and $\tau\mu^2=\beta\le u/\ell_-$.

\begin{proposition}[loops in the transitional zone]\label{prop:turn-loops}
\begin{enumerate}[label=\textup{(\alph*)},leftmargin=*]
\item In the variables \eqref{eq:turn-mu} the return map of the level $\mathcal E_*+\tau^2$
is, on the compact sets of $(z,p)$,
\begin{equation}\label{eq:turn-loop-step}
 \mathcal P=\id+\varsigma\,X_{\tau,\mu}+O\bigl(\varsigma\,(\eta^{1/3}+\psi_1)\bigr),
\end{equation}
in every $C^k$, uniformly in the range \eqref{eq:turn-range}, where $X_{\tau,\mu}$ is the
Hamiltonian field of the function
\[
 \mathcal K_{\tau,\mu}(z,p)=\tfrac12\,k_\pm(\tau)\,p^2+\tfrac16\,\mu\,\partial_J^2\varpi\;p^3
 +T(e)\,\bar Z_e(z),\qquad k_\pm(\tau)=\frac{\partial_J\varpi}{\tau},
\]
with the derivatives of\/ $\varpi$ and the functions $T$, $\bar Z_e$ taken at the point
$e=e_\pm(\tau)$ of the branch. The function $k_\pm$ is analytic up to $\tau=0$ and
$k_\pm(0)=\mp2a_*\sqrt{c_*}\,\sign J_0'(e_*)\ne0$.
\item For every $(\tau,\mu)\in[0,\tau_1]\times[0,\ell_-^{-3/4}]$ the field $X_{\tau,\mu}$ has
the saddle $(z_0,0)$, where $z_0$ is the critical point of\/ $\bar Z_e$ with
$k_\pm\bar Z_e''<0$, and this saddle has a homoclinic orbit which makes one turn in $z$ and
lies in the half-plane where $k_\pm\,\partial_J^2\varpi\,p^3\ge0$.
\item If\/ $\tau_1$, $\eta_1$, $\psi_1$ are small enough, then for $0<\eta\le\eta_1$ and
$\tau$ in the range \eqref{eq:turn-range} the conclusions of
Proposition~\textup{\ref{prop:regular-loops}} hold for each of the two cycles of
Proposition~\textup{\ref{prop:turn-cycles}}, with the window
$[z_0+\frac14,z_0+\frac34]$ and the homoclinic orbit of\/ \textup{(b)}; here the cycle of
Proposition~\textup{\ref{prop:turn-cycles}} with $Q(0,0)=dJ_0^\pm/d\tau(0)$, that is, with the
index $\pm\sign J_0'(e_*)$, is taken in the variables \eqref{eq:turn-mu} with the sign $\pm$.
\end{enumerate}
\end{proposition}

\begin{proof}
(a) On the branch $\varpi=0$, so by Lemma~\ref{lem:return}(b)
\[
 z'-z=\partial_J\varpi\,\tau\mu p+\tfrac12\partial_J^2\varpi\,(\tau\mu p)^2
 +O\bigl((\tau\mu)^3+\eta\bigr),\qquad
 p'-p=\frac{\eta}{\tau\mu}\,a_2=\varsigma\,a_2 ,
\]
and after the division by $\varsigma=\tau^2\mu$ the remainder of the first relation is
$O(\tau\mu^2+\tau\mu)$, while $a_2=-T\bar Z_e'(z)+O(\tau\mu+\eta+\psi_1)$. The derivative
of $\partial_J\varpi$ along the branch with respect to $\tau$ at $\tau=0$ is
$\partial_J^2\varpi\cdot dJ_0^\pm/d\tau$, and $dJ_0^\pm/d\tau=\pm c_*^{-1/2}\sign J_0'(e_*)$
at $\tau=0$ by the definition of $c_*$.

(b) Multiplying the function by $\sign k_\pm$ we may assume that $k_\pm>0$; then the saddle
is the maximum of the harmonic $\mathsf w=T\bar Z_e$, and its level is given by
$\frac12k_\pm p^2+\mathsf a_3p^3=\max\mathsf w-\mathsf w(z)$. On the half-line where
$\mathsf a_3p^3\ge0$ the left-hand side is a strictly monotone function of $p$ which
vanishes at $p=0$, so the equation has a unique solution there, and it is bounded in terms
of $k_\pm$ and of the oscillation of\/ $\mathsf w$. On this curve
$\dot z=k_\pm p+3\mathsf a_3p^2$ does not vanish except at the saddle.

(c) Suppose that the assertion is false. Then there is a sequence of maps with
$\eta\to0$, $\psi_1\to0$ and with $\tau$ in the range \eqref{eq:turn-range} for which one of
the conclusions fails. Passing to a subsequence we may assume that $(\tau,\mu)$ converges.
Then $\varsigma\to0$, the fields $X_{\tau,\mu}$ converge, and by (a) the maps satisfy the
hypotheses of Proposition~\ref{prop:saddle-step} in the form of
Remark~\ref{rem:saddle-step}(2). The fixed point which tends to the saddle of the limit
field has $p\to0$, hence $(J-J_*)/\tau-(J_0^\pm(\tau)-J_*)/\tau=\mu p\to0$, while
$(J_0^\pm(\tau)-J_*)/\tau$ tends to $dJ_0^\pm/d\tau(0)=\pm c_*^{-1/2}\sign J_0'(e_*)$, which is
the value $Q(0,0)$ of the fixed point of Proposition~\ref{prop:turn-cycles} with the index
$\pm\sign J_0'(e_*)$; thus the labels $\pm$ of the two propositions agree if $J_0'(e_*)>0$
and are exchanged if $J_0'(e_*)<0$. The angle of the fixed point tends to the critical point
$z_0$, which is the one selected in Proposition~\ref{prop:turn-cycles} for this index: by
(a), $k_\pm(0)=-2a_*c_*\,dJ_0^\pm/d\tau(0)$, so the conditions $k_\pm\bar Z_e''<0$ and
$a_*Q(0,0)\,\bar Z_*''>0$ agree, at $\tau=0$ and, by continuity, on $[0,\tau_1]$. By the
uniqueness in Proposition~\ref{prop:turn-cycles} the fixed point belongs to the cycle of that
proposition with this index. Now the argument of Proposition~\ref{prop:regular-loops} applies to the
homoclinic orbit of (b) and leads to a contradiction.
\end{proof}

\subsection{The far end}\label{ss:active-far}
For large $e$ we divide the momenta by $\sqrt e$ and multiply the time by $\sqrt e$:
\begin{gather*}
 I=\sqrt e\;\mathsf i,\qquad J=\sqrt e\;\mathsf j,\qquad\mathsf R=\frac1e,\qquad
 \mathsf s=\frac\eta e,\\
 \mathsf H=e\,\Bigl(\tfrac A2(\mathsf i+b\mathsf j)^2+\tfrac D2\mathsf j^2+\mathsf R\,V(x)
 +\mathsf s\,Z(z)+\mathsf R\,\Psi\Bigr).
\end{gather*}
The expression in the brackets, with\/ $\Psi=0$, is the model with the potential\/
$\mathsf RV$ and the strength\/ $\mathsf s$, and we regard\/ $\mathsf R\ge0$ and\/
$\mathsf s\ge0$ as independent parameters. Let $T_{\mathsf R}(\cdot)$ be the function $T$
for the potential\/ $\mathsf RV$; it is analytic in $\mathsf R\ge0$ and in its argument
near $1$, and $T_0(\varepsilon)=(2A\varepsilon)^{-1/2}$. The rotation with the label $e$
corresponds to the energy $1$ of the rescaled pendulum, so we consider the rescaled level
and momentum
\[
 \mathcal E_{\mathsf R}=1+\tfrac D2\,\mathsf j_0^2,\qquad
 \mathsf j_0=\mathsf j_0(\mathsf R)=-\frac{\sigma b}{D\,T_{\mathsf R}(1)} ,
\]
for which $e\,\mathcal E_{\mathsf R}=\mathcal E_0(e)$ and $\sqrt e\,\mathsf j_0=J_0(e)$ when\/
$\mathsf R=1/e$.

\begin{proposition}[the far end]\label{prop:far}
Let $e_1'>e_*$, and let\/ $\mathsf S\subset\Z^2$ be a finite set. There are $\mathsf s_1>0$,
$\psi_1>0$ and constants $c_1$, $C_{\mathsf S}$, where $c_1$ depends only on $A,b,D,V$ and
$e_1'$, such that the following holds for\/ $0\le\mathsf R\le1/e_1'$, $0<\mathsf s\le\mathsf s_1$
and for $\Psi=\eta\Psi_1$, where $\Psi_1$ has the spectrum in\/ $\mathsf S$ and coefficients at
most $\psi_1$.
\begin{enumerate}[label=\textup{(\alph*)},leftmargin=*]
\item The return map of the rescaled system on the level $\mathcal E_{\mathsf R}$ has a fixed
point $(z_c,\mathsf j_c)$, analytic in $(\mathsf R,\mathsf s)$ up to $\mathsf R=0$ and
$\mathsf s=0$ and in the coefficients of\/ $\Psi_1$, with
$\mathsf j_c=\mathsf j_0(\mathsf R)$ at $\mathsf s=0$, and with $z_c=0$ at\/ $\mathsf R=0$ if\/
$\Psi_1=0$. For\/ $\mathsf R=1/e>0$ and\/ $\mathsf s=\eta/e$ it is the cycle
$\gamma^\sigma(e)$ of Proposition~\textup{\ref{prop:regular}}. It is hyperbolic with positive
multipliers, and the conclusions of Proposition~\textup{\ref{prop:regular-loops}} hold for
it, with\/ $\mathsf s$ in the role of $\eta$.
\item The period of $\gamma^\sigma(e)$ is $e^{-1/2}\,\mathsf B(1/e,\eta/e)$ with an analytic
positive function\/ $\mathsf B$, and there is $e_2$ such that for $e\ge e_2$ and
$\eta\le\mathsf s_1e_1'$ the period decreases, so that $d\mathcal T/d\mathcal E<0$.
\item On $\gamma^\sigma(e)$, as functions of $x$ with one derivative,
\[
 |z-z_c|\le c_1\,\frac{1+\eta}{e},\qquad
 \Bigl|\frac{I}{\sqrt e}-\sigma\sqrt{\tfrac2A}\,\frac CD\Bigr|
 +\Bigl|\frac{J}{\sqrt e}+\frac{Ab}{C}\,\frac{I}{\sqrt e}\Bigr|\le c_1\,\frac{1+\eta}{e} ,
\]
and $|z_c|\le c_1/e+C_{\mathsf S}\psi_1$; for\/ $\Psi_1=0$ the first bound holds in the form
$|z-z_c|\le c_1/e$.
\end{enumerate}
\end{proposition}

\begin{proof}
(a) For $0\le\mathsf R\le1/e_1'$ the turn of the rescaled pendulum with the energy near $1$
has a velocity bounded away from zero, so Lemma~\ref{lem:return} holds for the rescaled
system uniformly up to $\mathsf R=0$, with\/ $\mathsf s$ in place of $\eta$ and with
\[
 \varpi_{\mathsf R}(\mathcal E,\mathsf j)=\sigma b+D\mathsf j\,
 T_{\mathsf R}\bigl(\mathcal E-\tfrac D2\mathsf j^2\bigr),\qquad
 \kappa_{\mathsf R}:=\partial_{\mathsf j}\varpi_{\mathsf R}
 =D\,T_{\mathsf R}(1)-D^2\mathsf j_0^2\,T'_{\mathsf R}(1)
\]
at the point $(\mathcal E_{\mathsf R},\mathsf j_0)$. For $\mathsf R=1/e>0$ we have
$\kappa_{\mathsf R}=\sqrt e\,\partial_J\varpi\ne0$ by Lemma~\ref{lem:branch}, because
$e>e_*$. For\/ $\mathsf R=0$ we get $D^2\mathsf j_0^2=2Ab^2$ and
$\kappa_0=(D+Ab^2)/\sqrt{2A}=C/\sqrt{2A}\ne0$. Hence $\kappa_{\mathsf R}$ is bounded away
from zero on $[0,1/e_1']$ and has the sign of $D$. The mean value $\bar Z$ of
Lemma~\ref{lem:return}(c) is defined up to $\mathsf R=0$, where the unperturbed turn is
uniform and $\bar Z=Z$. In the rescaled Hamiltonian the correction is $\mathsf R\,\Psi=\mathsf
s\,\Psi_1$, so it enters as in Proposition~\ref{prop:regular}, with\/ $\mathsf s$ in place of
$\eta$. Now the proofs of Propositions~\ref{prop:regular}
and~\ref{prop:regular-loops} apply without changes, with the compact set of the parameters
$\mathsf R\in[0,1/e_1']$ and the finite set\/ $\mathsf S$. At\/ $\mathsf R=0$ the selected
critical point is the one with $\kappa_0Z''<0$, that is, $z=0$. For\/ $\mathsf R=0$,
$\Psi_1=0$ and every\/ $\mathsf s$ the rescaled system has the cycle on which $z=0$ (see the
proof of (c)), and by the uniqueness of the fixed point it is the cycle of $(z_c,\mathsf j_c)$;
thus $z_c=0$ in this case.

(b) The time of the turn of the rescaled system is an analytic positive function of\/
$(\mathsf R,\mathsf s)$, and the time of the original system is $e^{-1/2}$ times it. Its
derivative in $e$ is $e^{-3/2}(-\frac12\mathsf B+O(1/e))$, where the last term contains the
derivatives of\/ $\mathsf B$ multiplied by $1/e$ and $\eta/e$. The level of the cycle is
$\mathcal E_0(e)$, which increases.

(c) For\/ $\mathsf R=0$, $\Psi_1=0$ and every\/ $\mathsf s$ the rescaled system has, on a level
close to $\mathcal E_0$, the cycle on which $z=0$, $\mathsf j$ is constant and
$\mathsf i+b\mathsf j=\sigma\sqrt{2/A}$ up to $O(\mathsf s)$; for $\mathsf s=0$ on this
cycle $\mathsf j=\mathsf j_0(0)=-\sigma b\sqrt{2A}/D$, hence
$\mathsf i=\sigma\sqrt{2/A}\,(1+Ab^2/D)$ and $\mathsf j+(Ab/C)\,\mathsf i=0$. The cycle of
(a) depends analytically on $(\mathsf R,\mathsf s)$ and on the coefficients of\/ $\Psi_1$ as a
curve, and the terms with\/ $\Psi_1$ in the rescaled Hamiltonian have the factor\/ $\mathsf s$.
Hence, with the derivatives in $x$, it differs from this cycle by at most
$c_1\mathsf R+C_{\mathsf S}\mathsf s\psi_1$ in the angle $z-z_c$ and by at most
$c_1(\mathsf R+\mathsf s)+C_{\mathsf S}\mathsf s\psi_1$ in the rescaled momenta, where $c_1$ is
obtained for $\Psi_1=0$ and depends only on the model and on $e_1'$, while $C_{\mathsf S}$
depends also on\/ $\mathsf S$. We decrease $\psi_1$ so that $C_{\mathsf S}\psi_1\le1$. Since
$\mathsf R=1/e$ and $\mathsf s=\eta/e$, this gives the first two bounds after $c_1$ is replaced
by $c_1+1$, and the first one in the form $|z-z_c|\le c_1/e$ if\/ $\Psi_1=0$. Finally, for
$\Psi_1=0$ we have $z_c=0$ at\/ $\mathsf R=0$ by (a), hence $|z_c|\le c_1\mathsf R$ after
enlarging $c_1$, and the coefficients of\/ $\Psi_1$ change $z_c$ by at most
$C_{\mathsf S}\psi_1$.
\end{proof}

\subsection{Summary for the rotations}\label{ss:active-summary}
We collect the results of this section; the ranges of the label $e$ treated by the
propositions are shown in Figure~\ref{fig:active-branch}. Let $e_\flat>0$ be a number, the \emph{mark}, with
$e_\flat<e_*$ if $D<0$.

\begin{proposition}[the rotations above the mark]\label{prop:rotations}
There are $\eta_1>0$ and $\psi_1>0$, depending on the model, on $e_\flat$ and on a given
finite set, and a number $e_1>e_\flat$, depending on the model and on $e_\flat$, such that for
$0<\eta\le\eta_1$, every $e_{\mathrm{cut}}\ge e_1$ and every correction $\Psi=\eta\Psi_1$
with a spectrum in the given set and with the coefficients of\/ $\Psi_1$ at most
$\psi_1$ the following holds for $\sigma=\pm1$.
\begin{enumerate}[label=\textup{(\alph*)},leftmargin=*]
\item If $D>0$, the cycles $\gamma^\sigma(e)$, $e_\flat\le e\le e_{\mathrm{cut}}$, form an
analytic family, which is parametrized by the level and has a twist. If $D<0$, the same is
true for the two families of the cycles $\gamma^\sigma(e)$ with $e_\flat\le e\le e_-$ and
with $e_+\le e\le e_{\mathrm{cut}}$, where $e_\pm=e_\pm(u\sqrt{\ell_-})$ are the two points
with $\mathcal E_0(e_\pm)=\mathcal E_*+\ell_-\eta^{2/3}$. All these cycles are simple, have
the winding $(\sigma,0)$ and are hyperbolic in their levels with positive multipliers.
\item Each of these cycles has a window with a splitting function $d$, of class $C^k$ in the
abscissa $q$, the label $e$ and the coefficients of\/ $\Psi_1$, for every $k$, such that $d$
has a zero, and if $d$ has no zero in the window with $d'=d''=0$, then it has a simple zero,
which is a point of a homoclinic orbit transverse in the level.
\item If $D<0$, the functions $d_1,d_2$ of Proposition~\textup{\ref{prop:turn-links}} are
defined, and the conclusion of Proposition~\textup{\ref{prop:turn-links}(c)} holds for the
cycles $\gamma^\sigma(e)$ of the two families on the levels $\mathcal E_*+u^2\ell$.
\item The cycle $\gamma^\sigma(e_{\mathrm{cut}})$ satisfies the estimates of
Proposition~\textup{\ref{prop:far}(c)} with $e=e_{\mathrm{cut}}$, with a constant $c_1$
which depends on the model only, and $e_1>4\,(1+A|b|/|C|)\,c_1$; only the constant
$C_{\mathsf S}$ of the bound for $z_c$ there depends also on the given finite set.
\end{enumerate}
\end{proposition}

\begin{proof}
We choose $\ell_\pm$ and the windows of Proposition~\ref{prop:turn-links}, then $\tau_1$ by
Propositions~\ref{prop:turn-cycles} and~\ref{prop:turn-loops}. In
Proposition~\ref{prop:far} we take a number $e_1'>e_*$ and the given finite set, which gives
the constant $c_1$, independent of this set, and the number $e_2$; increasing $e_2$, we may
assume that $e_2\ge e_1'$. We put
$e_1=\max\{e_1',\,2e_*+1,\,e_\flat+1,\,4(1+A|b|/|C|)c_1+1\}$.
Then we apply Propositions~\ref{prop:regular}
and~\ref{prop:regular-loops} to the compact set of the values $e\in[e_\flat,e_2]$ with
$\mathcal E_0(e)\ge\mathcal E_*+\tau_1^2/2$. These three kinds of values of $e$ cover
$[e_\flat,e_-]\cup[e_+,\infty)$, and on the overlaps the cycles coincide by the uniqueness
statements. The twist is given by Proposition~\ref{prop:regular}(c), by
\eqref{eq:turn-twist} and by Proposition~\ref{prop:far}(b), and the hyperbolicity by the
same propositions. The condition $\mathsf s=\eta/e\le\mathsf s_1$ of
Proposition~\ref{prop:far} holds for $e\ge e_1'$ if $\eta_1\le\mathsf s_1e_1'$.
\end{proof}

Note that the threshold $\eta_1$ does not depend on $e_{\mathrm{cut}}$: the far cut is
chosen after the strength.

\section{The passage near the old saddle}\label{sec:longpass}

In this section we continue the family of the rotations of the model of two active angles
to small values of the energy $e$ of the pendulum. There the orbit spends a long time near
the old saddle, the return map is not close to the identity in any scaling, and the
homoclinic orbits are obtained by a variational argument. At the end of the family we find
the cycle $C_s$, which lies near the old saddle, and its connections with the last rotation.
Throughout the section $\Psi=0$; the correction is taken into account in
Section~\ref{sec:correction}.

\subsection{Coordinates}\label{ss:long-coordinates}
The reflection $(x,I)\mapsto(-x,-I)$ transforms the Hamiltonian \eqref{eq:active-H} into a
Hamiltonian of the same form with $-b$ in place of $b$ and $V(-x)$ in place of $V(x)$; the
reflection $(z,J)\mapsto(-z,-J)$ changes the sign of $b$ and preserves $Z$. Hence it is
sufficient to consider the rotations with $\sigma=1$ in the case
\[
 0<b<\tfrac18 ,
\]
which we assume in this section. Let $X\in\R$ be the lift of the angle $x$. We use the
variables
\[
 y=z-bX,\qquad v=\dot X=A\,(I+bJ),\qquad J=r\,p,\qquad\delta=\frac{\eta}{r^2},
\]
where $r>0$ is a parameter. Then $I\,dx+J\,dz=\frac vA\,dX+r\,p\,dy$,
\begin{equation}\label{eq:long-H}
 \mathsf H=\frac{v^2}{2A}+V(X)+r^2\Bigl(\tfrac D2\,p^2+\delta\,Z(y+bX)\Bigr),\qquad
 g:=\frac{\mathsf H}{r^2},
\end{equation}
and the equations of motion are
\begin{equation}\label{eq:long-system}
 \dot X=v,\qquad\dot v=-AV'(X)-Ab\,r^2\delta\,Z'(y+bX),\qquad
 \dot y=rD\,p,\qquad\dot p=-r\,\delta\,Z'(y+bX).
\end{equation}
The system is invariant under the shift $y\mapsto y+1$ and under
$(X,y)\mapsto(X+1,y-b)$; thus, when the lift of $X$ is decreased by one, $b$ is added to
$y$. We put
\[
 \lambda_s=\sqrt{-AV''(0)},\qquad-AV'(X)=\lambda_s^2X+\mathsf N(X),\qquad
 p_*=-\frac bD ,
\]
where $\mathsf N$ is analytic and vanishes at the origin to the second order, and we denote
by $z_m$ the point of maximum of $Z$. In the estimates $r$ and $\delta$ are regarded as
independent parameters; negative values of $\delta$ are admitted.

Let $\mathsf a>0$ be a small number; it is fixed in Section~\ref{ss:long-connections},
depending only on the model, and until then the results hold for every $\mathsf a$ in an
interval $(0,\mathsf a_0]$, with numbers $r_0$, $\delta_0$ and constants which depend on
$\mathsf a$. The sections
$\Sigma_-=\{X=-\mathsf a\}$ and $\Sigma_+=\{X=\mathsf a\}$, considered modulo the shifts of
the lift, cut an orbit with $v>0$ into \emph{inner passages}, from $\Sigma_-$ to $\Sigma_+$
through a neighbourhood of the old saddle, and \emph{outer passages}, from $\Sigma_+$ to the
next copy of\/ $\Sigma_-$ \textup{(}Figure~\ref{fig:sections}(a)\textup{)}. On a level $g$ and for $v>0$ the pair $(y,p)$ is a system of
coordinates on each section, and the restriction of the symplectic form is
$r\,dp\wedge dy$.

\input{figures/fig-sections}

The strength and the parameter $r$ are related as follows. For a number $r_0>0$, which will
be chosen small, and for $0<\eta<r_0^2e^{-0.93\lambda_s/r_0}$ let $r_c=r_c(\eta)\in(0,r_0)$
be the root of
\begin{equation}\label{eq:rc}
 \eta=r_c^2\,\exp\Bigl(-\frac{0.93\,\lambda_s}{r_c}\Bigr).
\end{equation}
The right-hand side is an increasing function of $r_c$, so the root is unique, it tends to
zero with $\eta$, and
\begin{equation}\label{eq:delta-bound}
 0<\delta=\frac\eta{r^2}\le\exp\Bigl(-\frac{0.93\,\lambda_s}{r}\Bigr)\qquad
 \text{for }r_c\le r\le r_0 ,
\end{equation}
with the equality for $r=r_c$. The number $0.93$ can be replaced by any number between
$0.88$ and $0.99$: the argument uses the two inequalities
\begin{equation}\label{eq:exponents}
 1.005\cdot0.85<0.88<0.93<0.990025=0.995^2 .
\end{equation}

\subsection{An inner passage in a given time}\label{ss:long-bvp}
We fix $\nu=\lambda_s/2$ and, for $T>0$, the weight
\[
 w_T(t)=\mathsf a\,\bigl(e^{-\nu t}+e^{-\nu(T-t)}\bigr)+r^2,\qquad0\le t\le T .
\]

\begin{lemma}[passage in a given time]\label{lem:bvp}
There is $\mathsf a_0>0$, and for every $\mathsf a\in(0,\mathsf a_0]$ there are
$r_0,\delta_0>0$ and constants $C_k$, such that the following holds for $0<r\le r_0$,
$|\delta|\le\delta_0$, $\frac34\le L\le\frac54$, $y_0\in\R$ and\/
$|p_0-p_*|\le\frac12|p_*|$. Let $T=L/r$.
\begin{enumerate}[label=\textup{(\alph*)},leftmargin=*]
\item The system \eqref{eq:long-system} has exactly one solution on $[0,T]$ such that
\[
 X(0)=-\mathsf a,\qquad X(T)=\mathsf a,\qquad y(0)=y_0,\quad p(0)=p_0,\qquad
 \sup|X|\le6\mathsf a .
\]
It satisfies $|X(t)|<\mathsf a$ for $0<t<T$, and $|X|+|v|\le C_0\,w_T$.
\item The solution depends analytically on $(y_0,p_0,L,\delta)$ and on $r$. The derivatives
of $X$ and $v$, as functions of $t/T$, of orders at most $k$ with respect to $y_0$, $p_0$,
$L$, $\delta$ and the operator $r\partial_r$ are bounded by $C_k\,w_T$, and those of
$y$ and $p$ by $C_k$.
\item $v(0)$ and $v(T)$ are equal to
$\lambda_s\mathsf a\coth\bigl(\tfrac12\lambda_sT\bigr)+O(\mathsf a^2+r^2)$; in
particular they are greater than $\frac12\lambda_s\mathsf a$.
\item The value of $g$ on the solution is $\frac D2\,p_0^2+O(r^2+|\delta|)$, with the
derivatives of\/ \textup{(b)}.
\end{enumerate}
\end{lemma}

\begin{proof}
(a) Given a continuous function $X$ on $[0,T]$ with $|X|\le6\mathsf a$, let $(y,p)$ be the
solution of the last two equations of \eqref{eq:long-system} with the initial values
$(y_0,p_0)$. On the interval of length $T=L/r$ the right-hand sides are of order $r$, so
$y$ and $p-p_0=O(\delta)$ are bounded, and they depend on $X$ in a Lipschitz way:
$\sup(|y_1-y_2|+|p_1-p_2|)\le C|\delta|\sup|X_1-X_2|$. The first two equations are
\[
 (\lambda_s^2-\partial_t^2)\,X=-\mathsf N(X)+Ab\,r^2\delta\,Z'(y+bX),\qquad
 X(0)=-\mathsf a,\quad X(T)=\mathsf a .
\]
Let $X_{\mathsf a}=\mathsf a\,\bigl(\sinh\lambda_st-\sinh\lambda_s(T-t)\bigr)/\sinh\lambda_sT$
be the solution of the homogeneous equation with these boundary values, and let
$\mathfrak G$ be the inverse of the operator $\lambda_s^2-\partial_t^2$ with zero boundary
values. By the maximum principle, if\/ $|\phi|\le c\,w$ for a positive function $w$ with
$(\lambda_s^2-\partial_t^2)w\ge(\lambda_s^2-\nu^2)w$, then
$|\mathfrak G\phi|\le c\,w/(\lambda_s^2-\nu^2)$. The weight $w_T$ has this property, and
$|X_{\mathsf a}|\le w_T$. We look for a fixed point of the map
\[
 X\longmapsto X_{\mathsf a}+\mathfrak G\bigl[-\mathsf N(X)+Ab\,r^2\delta\,Z'(y+bX)\bigr]
\]
in the set $\{|X|\le2w_T\}$. There $|\mathsf N(X)|\le C(\mathsf a+r^2)\,w_T$, and the
second term is at most $C|\delta|\,r^2\le C|\delta|\,w_T$; hence the set is mapped into
itself if\/ $\mathsf a$, $r_0$ and $\delta_0$ are small. In the norm
$\sup|X|/w_T$ the map is a contraction: the Lipschitz constant of\/ $\mathsf N$ on the set is
$C(\mathsf a+r^2)$, and the dependence on $X$ through $(y,p)$ and through the
argument of $Z'$ contributes at most
$C r^2|\delta|\sup|X_1-X_2|\le C|\delta|\,(2\mathsf a+r^2)\,w_T\sup(|X_1-X_2|/w_T)$.
This gives the existence and the uniqueness among the solutions with $|X|\le2w_T$. Here
$2w_T\le6\mathsf a$ if $r_0^2\le\mathsf a$. A solution with $\sup|X|\le6\mathsf a$ satisfies
the same integral equation, and the map is a contraction also in the uniform norm on the
set $\{\sup|X|\le6\mathsf a\}$, which is proved in the same way; so it is the same solution.
The bound for $v=\dot X$ follows from the bounds for $X$ and for
$\ddot X=\lambda_s^2X+\mathsf N(X)-Ab\,r^2\delta Z'$ on the intervals of length one, on which
$w_T$ changes by a bounded factor.

If $X$ had a maximum at an interior point with a value at least $\mathsf a$, then at this
point $\ddot X\ge\lambda_s^2\mathsf a-C\mathsf a^2-Cr^2|\delta|>0$, which is impossible; in
the same way $X>-\mathsf a$ inside.

(b) For $r>0$ the solution is a nondegenerate fixed point of an analytic map, so it is
analytic in the parameters. We use the time $t/T$, in which the interval does not depend on
the parameters. The derivative of the fixed point equation with respect to a parameter is a
linear equation of the same kind for the derivative of $X$, with the same contracting
operator and with an inhomogeneous term which contains the derivatives of lower orders and
the derivatives of the equation with respect to the parameter. For $y_0$, $p_0$ and $\delta$
the latter are bounded by $Cr^2\le Cw_T$; for $L$ and
$r\partial_r$ they contain also the terms $\lambda_s^2X$, $\mathsf N(X)$ and the derivative
of $X_{\mathsf a}$, multiplied by bounded factors. The solution operator $\mathfrak G$
applied to a function bounded by $w_T$ is bounded by $w_T$; here it is essential that
$\nu<\lambda_s$, because $\mathfrak G$ applied to $e^{-\lambda_st}$ is of order
$t\,e^{-\lambda_st}$. By induction on the order we obtain the bounds for $X$, and then for
$v$ as in (a). The bounds for $y$, $p$ follow from their equations.

(c) For $X_{\mathsf a}$ the derivative at the ends is
$\lambda_s\mathsf a\coth(\frac12\lambda_sT)$. The remaining part of $X$ is $\mathfrak G\phi$
with $|\phi|\le C(\mathsf a+r^2)\,w_T+C|\delta|\,r^2$, and near the ends
$w_T\le2\mathsf a+r^2$; its derivative at the ends is bounded as in (a), by
$C(\mathsf a^2+r^2)$.

(d) For $t$ in the middle third of the interval
$w_T\le r^2+2\mathsf ae^{-\nu T/3}\le2r^2$ if $r_0$ is small, so
$\frac{v^2}{2A}+V(X)=O(w_T^2)=O(r^4)$ there, with the derivatives, and $p=p_0+O(\delta)$. The
value of $g$ is computed at such a point.
\end{proof}

On an outer passage $X$ increases from $\mathsf a$ to $1-\mathsf a$. If $g$ is bounded, then
on the level $r^2g$ we have $\frac{v^2}{2A}\ge-V(X)-Cr^2\ge c_{\mathsf a}>0$ there, because
$V<0$ outside the integers. Hence the outer passage takes a time which is bounded and
bounded away from zero, and the map
\[
 \mathcal O_g:(y,p)\longmapsto\bigl(y+r\,\mathsf o_1,\ p+r\delta\,\mathsf o_2\bigr)
\]
from\/ $\Sigma_+$ to the next copy of\/ $\Sigma_-$ along the level $g$ is defined, with
functions $\mathsf o_1,\mathsf o_2$ which are analytic in $(y,p,g,\delta)$ and in $r$ up to
$r=0$ and are bounded together with their derivatives. It preserves the form
$dp\wedge dy$. After the outer passage we decrease the lift of $X$ by one, which adds $b$ to
$y$.

\subsection{The long rotations}\label{ss:long-cycles}
Consider an inner passage as in Lemma~\ref{lem:bvp}, followed by an outer passage and the
change of the lift. Let $(y_1,p_1)$ be the coordinates of the end point on $\Sigma_-$, and
\[
 \mathsf f_1=y_1-y_0,\qquad\mathsf f_2=\frac{p_1-p_0}{\delta},
\]
which are functions of $(y_0,p_0,L)$ and of the parameters $r$, $\delta$; the second one is
defined also for $\delta=0$, because $p_1-p_0$ is the integral of $-r\delta Z'$.

\begin{lemma}\label{lem:long-f}
With the derivatives of all orders in $(y_0,p_0,L,\delta)$ and $r\partial_r$,
\begin{equation}\label{eq:long-f}
 \mathsf f_1=b+LD\,p_0+O(r+|\delta|),\qquad
 \mathsf f_2=-\int_0^LZ'(y_0+Dp_0\,t)\,dt+O(r+|\delta|),\qquad
 g=\tfrac D2\,p_0^2+O(r+|\delta|).
\end{equation}
Let\/ $\mathsf m$ be the derivative of the value $X(T)$ with respect to the initial velocity
$v(0)$ for fixed $T$ and fixed initial values $X(0)=-\mathsf a$, $y_0$, $p_0$. Then, after
decreasing\/ $\mathsf a_0$ and $r_0$,
\begin{equation}\label{eq:gL}
 0<\mathsf m\le C\exp\Bigl(\frac{1.005\,\lambda_sL}{r}\Bigr),\qquad
 \partial_Lg=-\frac{v(0)\,v(T)}{A\,r^3\,\mathsf m}<0 ,
\end{equation}
where the derivative of $g$ is taken for fixed $(y_0,p_0)$ and fixed $r,\delta$.
\end{lemma}

\begin{proof}
On the inner passage $\dot y=rDp$ and $p=p_0+O(\delta)$, so $y$ increases by
$LDp_0+O(\delta)$, and $p$ by
$-r\delta\int_0^TZ'(y+bX)\,dt$. Replacing $X$ by zero in the last integral we make an error
of order $r\delta\int_0^Tw_T\,dt=O(r\delta)$, and with $t'=rt$ we obtain the integral in
\eqref{eq:long-f}. The outer passage contributes $O(r)$ to $\mathsf f_1$ and to
$\mathsf f_2$, and the change of the lift adds $b$ to $y$. The statements about the
derivatives follow from Lemma~\ref{lem:bvp}(b) and from the properties of the outer map.

Since the solution of Lemma~\ref{lem:bvp} is unique and smooth in $T$, the initial velocity
$v(0)$ is a smooth function of $T$ for fixed $(y_0,p_0)$. Differentiating the condition
$X(T)=\mathsf a$ we get $\mathsf m\,\partial_Tv(0)+v(T)=0$. By Lemma~\ref{lem:bvp}(c),
$v(T)\ne0$; hence $\mathsf m\ne0$. At the initial point
$r^2g=\frac{v(0)^2}{2A}+V(-\mathsf a)+r^2(\frac D2p_0^2+\delta Z(y_0-b\mathsf a))$, so
$r^2\partial_Tg=v(0)\,\partial_Tv(0)/A=-v(0)v(T)/(A\mathsf m)$, and $\partial_L=r^{-1}\partial_T$.
For $\delta=0$ the first two equations are those of the pendulum, for which the time of the
passage from $-\mathsf a$ to $\mathsf a$ is a decreasing function $t_p$ of the initial
velocity; then $\mathsf m=-v(T)\,t_p'>0$. Since\/ $\mathsf m$ is continuous in $\delta$ and
does not vanish, it is positive. Finally, in the variables
$(\lambda_sX+v,\lambda_sX-v,y,p)$ the matrix of the equation in variations of
\eqref{eq:long-system} along the inner passage differs from
$\diag(\lambda_s,-\lambda_s,0,0)$ by $O(\mathsf a+r)$, so its solutions grow at most like
$\exp((\lambda_s+C(\mathsf a+r))t)$, which gives the bound for\/ $\mathsf m$ if\/
$C(\mathsf a_0+r_0)\le0.005\lambda_s$.
\end{proof}

\begin{proposition}[long rotations]\label{prop:long-cycles}
After decreasing $r_0$ and $\delta_0$, for $0<r\le r_0$, $|\delta|\le\delta_0$ and
$\frac34\le L\le\frac54$ the following holds.
\begin{enumerate}[label=\textup{(\alph*)},leftmargin=*]
\item The equations $\mathsf f_1=0$, $\mathsf f_2=0$ have exactly one solution $(y_0,p_0)$
in a fixed neighbourhood of the point $(z_m+\frac b2,-\frac b{DL})$. It is analytic in
$(L,\delta)$ and $r$, and the value of $g$ at it is
\[
 g_{\mathrm{cyc}}(L)=\frac{b^2}{2DL^2}+O(r+|\delta|),\qquad
 g_{\mathrm{cyc}}'(L)=-\frac{b^2}{DL^3}+O(r+|\delta|).
\]
\item Let $\delta>0$. The orbit which corresponds to the solution with $L=1$ is a simple
cycle $P_r$ with the winding $(1,0)$, hyperbolic in its level with positive multipliers.
\item Let $\eta>0$ be fixed and $\delta=\eta/r^2$, with $r_c(\eta)\le r\le r_0$. The level
$\mathcal E_P(r)$ and the period $\mathcal T_P(r)$ of $P_r$ satisfy
\[
 r\,\frac{d\mathcal E_P}{dr}=r^2\Bigl(\frac{b^2}D+O(r+\delta)\Bigr),\qquad
 r\,\frac{d\mathcal T_P}{dr}=-\frac1r+O(1).
\]
Thus the cycles $P_r$ form an analytic family which is parametrized by the level and has a
twist.
\end{enumerate}
\end{proposition}

\begin{proof}
(a) For $r=\delta=0$ the equations are $b+LDp_0=0$ and
$Z(y_0)-Z(y_0-b)=0$; indeed, with $Dp_0=-b/L$ the integral in \eqref{eq:long-f} is
$\frac Lb\,(Z(y_0)-Z(y_0-b))$. The second equation has the solution $y_0=z_m+\frac b2$, at
which the derivative of\/ $\mathsf f_2$ in $y_0$ is $4\pi L\sin(\pi b)/b>0$. Hence the
matrix\/ $\mathsf A_0$ of the derivatives of $(\mathsf f_1,\mathsf f_2)$ with respect to
$(y_0,p_0)$ has the determinant $-4\pi L^2D\sin(\pi b)/b+O(r+|\delta|)$, of the sign of\/
$-D$, and the implicit function theorem applies uniformly in $r$. The formulas for
$g_{\mathrm{cyc}}$ follow from \eqref{eq:long-f}.

(b) The orbit is closed, and it crosses $\Sigma_-$ once in a period, because $|X|<\mathsf a$
inside the inner passage by Lemma~\ref{lem:bvp}(a) and $X$ increases on the outer passage;
so the cycle is simple, and $z=y+bX$ returns to its value. Consider the map
$(y_0,p_0,L)\mapsto(\mathsf f_1,\mathsf f_2,g)$. The determinant of its derivative can be
computed in two ways. Eliminating the first two variables, we get
$\det\mathsf A_0\cdot g_{\mathrm{cyc}}'$, because along the family of (a) the total
derivative of $g$ is $g'_{\mathrm{cyc}}$. Eliminating $L$ by means of the equation
$g=\mathrm{const}$, we get $\partial_Lg$ times the determinant of the derivative of
$(\mathsf f_1,\mathsf f_2)$ along the level. The return map of\/ $\Sigma_-$ along the level
is $\mathcal R_-=\id+(\mathsf f_1,\delta\mathsf f_2)$, and it preserves the area. Hence at
the fixed point
\[
 2-\operatorname{tr}D\mathcal R_-=\det(D\mathcal R_--\id)
 =\frac{\delta\,\det\mathsf A_0\;g_{\mathrm{cyc}}'}{\partial_Lg}<0 ,
\]
because $\det\mathsf A_0$ and $g'_{\mathrm{cyc}}$ have the sign of\/ $-D$ and
$\partial_Lg<0$ by \eqref{eq:gL}. Thus the multipliers are positive and different from one.

(c) For a fixed $\eta$ the derivative along the family is given by the operator
$r\partial_r-2\delta\partial_\delta$. Applied to $\mathcal E_P=r^2g_{\mathrm{cyc}}(1)$ it
gives $2r^2g_{\mathrm{cyc}}+O(r^2(r+\delta))$, and applied to the period, which is $1/r$ plus
the time of the outer passage, it gives $-1/r+O(1)$.
\end{proof}

Note that the sign in (b) is obtained from the exact formula \eqref{eq:gL} for the partial
derivative of $g$, and not from the total derivative $g'_{\mathrm{cyc}}$, whose sign depends
on $D$; no lower bound for $|\partial_Lg|$ is used.

\subsection{Links and their action}\label{ss:long-links}
Now we consider the pieces of orbits between two consecutive crossings of the section
$\Sigma_+$: an outer passage followed by an inner one. Such a piece is called a
\emph{link} \textup{(}Figure~\ref{fig:sections}\textup{)}. We fix the level $g$ in a small neighbourhood of $b^2/(2D)$ and put
\[
 \mathsf d_0=\frac b5,\qquad\mathsf f(Y)=-\frac{Z(Y+b)-Z(Y)}{b},\qquad Y_*=z_m-\frac b2 .
\]
The function\/ $\mathsf f$ has two simple zeros in a period, $Y_*$ and $Y_*+\frac12$, and\/
$\mathsf f'(Y_*)=4\pi\sin(\pi b)/b>0$.

\begin{lemma}[links]\label{lem:links}
After decreasing $r_0$, $\delta_0$, for $0<r\le r_0$, $|\delta|\le\delta_0$ and for every
pair $(Y,Y')$ with $|Y'-Y|\le\mathsf d_0$ there is exactly one link of the level $g$ which
begins on $\Sigma_+$ at the angle $y=Y$ and ends on the next copy of\/ $\Sigma_+$ at the
angle $y=Y'$, such that its inner passage is as in Lemma~\textup{\ref{lem:bvp}} with
$|p_0-p_*|\le\frac15|p_*|$. The time of its inner passage is $L/r$ with
\begin{equation}\label{eq:link-L}
 L=1-\frac{Y'-Y}{b}+O(r+|\delta|).
\end{equation}
Let $p^-(Y,Y')$ and $p^+(Y,Y')$ be the values of $p$ at the beginning and at the end of the
link, and let\/ $\mathsf S(Y,Y')$ be the integral of the form $\frac vA\,dX+r\,p\,dy$ along
the link, divided by $r$. These functions are analytic, are invariant under the shift
$(Y,Y')\mapsto(Y+1,Y'+1)$, and:
\begin{enumerate}[label=\textup{(\alph*)},leftmargin=*]
\item $d\mathsf S=p^+\,dY'-p^-\,dY$;
\item $-\partial_Y\partial_{Y'}\mathsf S=\partial_{Y'}p^-=-\partial_Yp^+
\ge c\,r^{-3}\exp(-1.005\,\lambda_sL/r)>0$ with a constant $c>0$ depending on $\mathsf a$;
in particular
\begin{equation}\label{eq:twist-lower}
 -\partial_Y\partial_{Y'}\mathsf S\ge\exp\Bigl(-\frac{0.88\,\lambda_s}r\Bigr)\qquad
 \text{for }Y'-Y\ge0.16\,b ;
\end{equation}
\item on the diagonal
$p^+(Y,Y)-p^-(Y,Y)=\delta\,\bigl(\mathsf f(Y)+\mathsf e(Y)\bigr)$, where the function
$\mathsf e$ and its derivative are $O(r+|\delta|)$;
\item the derivatives of the first order of $L$ and of the initial values $(y_0,p_0)$ of
the inner passage with respect to $(Y,Y')$ are bounded uniformly in $r$.
\end{enumerate}
\end{lemma}

\begin{proof}
A link is determined by the data $(y_0,p_0,L)$ of its inner passage: its beginning is the
image of $(y_0-b,p_0)$ under the inverse of the outer map $\mathcal O_g$. By the properties
of the outer map and by \eqref{eq:long-f},
\[
 Y=y_0-b+O(r),\qquad Y'=y_0+LD\,p_0+O(\delta),\qquad g=\tfrac D2\,p_0^2+O(r+|\delta|),
\]
with the derivatives. For $r=\delta=0$ the map $(y_0,p_0,L)\mapsto(Y,Y',g)$ is a
diffeomorphism of the set $\{|p_0-p_*|\le\frac15|p_*|,\ \frac34\le L\le\frac54\}$ onto its
image, with the Jacobian
\[
 \mathsf Q_0=\det\begin{pmatrix}1&0&0\\1&LD&Dp_0\\0&Dp_0&0\end{pmatrix}=-(Dp_0)^2 ,
\]
and its inverse at the points with $g=b^2/(2D)$ is $p_0=p_*$, $y_0=Y+b$,
$L=1-(Y'-Y)/b$, which lies in $[\frac45,\frac65]$ for $|Y'-Y|\le\mathsf d_0$. A map which is
close in $C^1$ to a diffeomorphism of a compact set, modulo the common shift of the angles,
is a diffeomorphism onto an image which contains a slightly smaller set. This gives the
existence and the uniqueness of the link, \eqref{eq:link-L} and (d).

(a) For orbit segments of one level the differential of the integral of the canonical form
is the difference of its values at the ends, and $dX=0$ on $\Sigma_+$.

(b) By (a), $\partial_Y\partial_{Y'}\mathsf S=-\partial_{Y'}p^-=\partial_Yp^+$. The
Jacobian of $(Y,p^-,g)$ with respect to $(y_0,p_0,L)$ is $\partial_Lg$: for a fixed $g$ the
map $(y_0,p_0)\mapsto(Y,p^-)$ preserves the area, and subtracting from the first two rows
of the Jacobian matrix the last row, multiplied by the derivatives of $Y$ and $p^-$ in $g$,
we remove the dependence of the outer map on $g$. Hence
$\partial_{Y'}p^-$, the Jacobian of $(Y,p^-,g)$ with respect to $(Y,Y',g)$, is
$\partial_Lg/\mathsf Q$, where $\mathsf Q=\mathsf Q_0+O(r+|\delta|)$ is the Jacobian of
$(Y,Y',g)$. By \eqref{eq:gL} and Lemma~\ref{lem:bvp}(c) this is at least
$c\,r^{-3}\exp(-1.005\lambda_sL/r)$. If $Y'-Y\ge0.16\,b$, then $L\le0.85$ for small $r_0$
and $\delta_0$ by \eqref{eq:link-L}, and \eqref{eq:twist-lower} follows from
\eqref{eq:exponents}.

(c) For $Y'=Y$ we have $L=1+O(r+|\delta|)$, $y_0=Y+b+O(r)$, $Dp_0=-b+O(r+|\delta|)$, and
$p^+-p^-$ is $\delta$ times the function\/ $\mathsf f_2$ of \eqref{eq:long-f} for the
link; the integral there is
$-\int_0^1Z'(Y+b-bt)\,dt=\mathsf f(Y)$.
\end{proof}

By (a) the function\/ $\mathsf S$ is a generating function of the return map
$\mathcal R:(Y,p^-)\mapsto(Y',p^+)$ of the section $\Sigma_+$ along the level $g$, and (b)
says that this map has a twist, which is exponentially small in $1/r$.

\subsection{The minimizing homoclinic orbit}\label{ss:long-minimum}
Let $\delta>0$ satisfy \eqref{eq:delta-bound}, and let $g=g_P$ be the level of the cycle
$P_r$. By Lemma~\ref{lem:links}(c), for small $r_0$ the function $Y\mapsto\mathsf S(Y,Y)$ has
exactly two critical points in a period, both nondegenerate: a minimum at a point $m$ close
to $Y_*$ and a maximum close to $Y_*+\frac12$. A critical point of this function is a fixed
point of $\mathcal R$; by the uniqueness in Proposition~\ref{prop:long-cycles}(a) the
minimum $m$ corresponds to the cycle $P_r$. We put
\[
 \mathsf v(u)=\mathsf S(u,u)-\mathsf S(m,m),\qquad0\le\mathsf v\le C\delta ,
\]
and for $0\le w-u\le\mathsf d_0$ we define the \emph{cost}
\begin{equation}\label{eq:cost}
 \mathsf c(u,w)=\mathsf S(u,w)-\mathsf S(m,m)-\int_u^w\partial_2\mathsf S(t,t)\,dt
 =\mathsf v(u)+\iint_{u\le s\le t\le w}\bigl(-\partial_1\partial_2\mathsf S\bigr)(s,t)\,ds\,dt .
\end{equation}
The second expression is obtained by integrating the mixed derivative first in $s$ and
then in $t$. Thus $\mathsf c\ge0$, and $\mathsf c(u,w)=0$ only for $u=w\in m+\Z$.

A \emph{chain} is a sequence $(u_i)_{i\in\Z}$ with $u_i\le u_{i+1}\le u_i+\mathsf d_0$,
$u_i\to m$ as $i\to-\infty$ and $u_i\to m+1$ as $i\to+\infty$. Its cost is the sum of the
numbers $\mathsf c(u_i,u_{i+1})$. For a chain the sum of the integrals in \eqref{eq:cost} is
the integral over $[m,m+1]$, which does not depend on the chain; therefore the cost of a
chain is its action, the sum of the numbers $\mathsf S(u_i,u_{i+1})-\mathsf S(m,m)$, up to a
constant.

\begin{proposition}[minimizing chains]\label{prop:minimum}
After decreasing $r_0$, for $0<r\le r_0$ and $\delta$ as in \eqref{eq:delta-bound}:
\begin{enumerate}[label=\textup{(\alph*)},leftmargin=*]
\item there is a chain of the minimal cost;
\item every chain of the minimal cost is strictly increasing, satisfies
$m<u_i<m+1$ and $u_{i+1}-u_i<0.9\,\mathsf d_0$ for all $i$, and
\begin{equation}\label{eq:gluing}
 p^+(u_{i-1},u_i)=p^-(u_i,u_{i+1})\qquad\text{for all }i ;
\end{equation}
\item for such a chain the points $(u_i,p^-(u_i,u_{i+1}))$ form an orbit of the map
$\mathcal R$ which is homoclinic to the fixed point $(m,p^-(m,m))$ of the cycle $P_r$, and
the corresponding orbit of the model is a homoclinic orbit of $P_r$.
\end{enumerate}
\end{proposition}

\begin{proof}
(a) The chain which is equal to $m$ for $i\le0$, to $m+1$ for $i\ge n$ and increases by
$1/n$ at each step in between, with $1/n\le\mathsf d_0$, has a finite cost. Let
$(u^{(j)})$ be a sequence of chains whose costs tend to the infimum. Shifting the indices we
may assume that $u^{(j)}_{-1}<m+\frac12\le u^{(j)}_0$, and passing to a subsequence, that
$u^{(j)}_i$ converges for every $i$. The limit $(u_i)$ is nondecreasing with steps at most\/
$\mathsf d_0$, and since the terms of the cost are nonnegative and continuous, its cost does
not exceed the infimum. In particular $\mathsf c(u_i,u_{i+1})\to0$ as $i\to\pm\infty$, so
the limits of $u_i$ at $\pm\infty$ are zeros of\/ $\mathsf v$, that is, points of $m+\Z$;
since $m\le u_{-1}\le m+\frac12\le u_0\le m+1$, these limits are $m$ and $m+1$. Thus the
limit is a chain of the minimal cost.

(b) Let $(u_i)$ be a chain of the minimal cost. If $0.9\,\mathsf d_0\le w-u\le\mathsf d_0$
for a step $(u,w)=(u_i,u_{i+1})$, we insert the point $\frac12(u+w)$ between $u$ and $w$. By
\eqref{eq:cost} the cost decreases by the integral of\/ $-\partial_1\partial_2\mathsf S$
over the rectangle $[u,\frac{u+w}2]\times[\frac{u+w}2,w]$ minus\/
$\mathsf v(\frac{u+w}2)$. The rectangle contains the square
$[u,u+0.01b]\times[w-0.01b,w]$, on which $t-s\ge0.16\,b$. By \eqref{eq:twist-lower},
\eqref{eq:delta-bound} and \eqref{eq:exponents} the gain is at least
\[
 10^{-4}\,b^2\exp\Bigl(-\frac{0.88\,\lambda_s}r\Bigr)
 -C\exp\Bigl(-\frac{0.93\,\lambda_s}r\Bigr)>0
\]
for small $r_0$, which is impossible. Hence all the steps are less than $0.9\,\mathsf d_0$.

If $u_i=u_{i+1}\notin m+\Z$, we remove one of the two points and decrease the cost by\/
$\mathsf v(u_i)>0$. Suppose that $u_i=m$ and $u_{i+1}=w>m$. From \eqref{eq:cost} and
Lemma~\ref{lem:links}(a),
\[
 \partial_w\mathsf c(u,w)=p^+(u,w)-p^+(w,w),\qquad
 \partial_u\mathsf c(u,w)=p^+(u,u)-p^-(u,w).
\]
The derivative of\/ $\mathsf c(m,u)+\mathsf c(u,w)$ with respect to $u$ at $u=m$ is
therefore $p^+(m,m)-p^-(m,w)=p^-(m,m)-p^-(m,w)$, which is negative by
Lemma~\ref{lem:links}(b). Thus the cost decreases when the point $u_i$ is moved to the
right, which is impossible. In the same way, if $u_i<m+1=u_{i+1}$, the derivative of\/
$\mathsf c(u_i,w)+\mathsf c(w,m+1)$ in $w$ at $w=m+1$ is
$p^+(u_i,m+1)-p^+(m+1,m+1)>0$, and the cost decreases when $u_{i+1}$ is moved to the left.
Hence $m<u_i<m+1$ and the chain is strictly increasing. Now every $u_i$ can be varied in
both directions, and the vanishing of the derivative of\/
$\mathsf c(u_{i-1},u_i)+\mathsf c(u_i,u_{i+1})$ is \eqref{eq:gluing}.

(c) By \eqref{eq:gluing} the end of the link $(u_{i-1},u_i)$ and the beginning of the link
$(u_i,u_{i+1})$ are the same point of\/ $\Sigma_+$, since the velocity $v>0$ is determined by
the level. Thus the links form one orbit. As $i\to\pm\infty$ the points
$(u_i,p^-(u_i,u_{i+1}))$ tend to $(m,p^-(m,m))$ modulo the shift, and the orbit is not
periodic, because the sequence $(u_i)$ is strictly increasing and bounded.
\end{proof}

The minimizing orbit need not be transverse. The next lemma shows that a tangency
produces a zero of the third order of a splitting function, as in
Lemma~\ref{lem:splitting}(c).

\begin{lemma}[tangent minimizers]\label{lem:tangent-minimum}
Let $(u_i)$ be a chain of the minimal cost, and let $a_i$ be the points of its orbit,
with the coordinates $Y=u_i$, $p=p^-(u_i,u_{i+1})$. Suppose that the unstable and the stable curve of the fixed point of
$\mathcal R$, continued along the orbit, are tangent at the points $a_i$. Then for $i=0$ or
for $i=-1$ the common tangent at $a_i$ is not vertical. For every $i$ with this property the
two curves are graphs $p=f_u(Y)$ and $p=f_s(Y)$ near $a_i$, and the function $d=f_u-f_s$
satisfies
\[
 d(u_i)=d'(u_i)=d''(u_i)=0 .
\]
\end{lemma}

\begin{proof}
By Lemma~\ref{lem:links}(b) the derivative of the angle $Y'$ of the image with respect to
$p^-$ for a fixed $Y$ is positive. Hence the image under $\mathcal R$ of a vertical tangent
vector is not vertical, and the common tangent cannot be vertical both at $a_{-1}$ and at
$a_0$. Let it be not vertical at $a_i$; shifting the numbering we may assume that $i=0$. For
the same reason
the invariant directions at the fixed point are not vertical, so the local unstable and
stable curves are graphs over the angle, and the map $\mathcal R$ on the local stable curve,
and its inverse on the local unstable curve, are increasing contractions in the coordinate
$Y$.

For $q$ close to $u_0$ let $(u_i(q))_{i\le0}$ be the angles of the backward orbit of the
point $(q,f_u(q))$, and $(u_i(q))_{i\ge0}$ the angles of the forward orbit of the point
$(q,f_s(q))$; thus $u_0(q)=q$. For $q=u_0$ this is the given chain. We claim that for $q$
close to $u_0$ this is a chain. Indeed, for a large $i_1$ the points with $|i|\ge i_1$ lie
on the local curves, on the same side of the fixed point as the points of the given chain,
and from there on the sequence is monotone and converges; for $|i|\le i_1$ the strict
inequalities $u_i<u_{i+1}<u_i+0.9\,\mathsf d_0$ hold by continuity. Let $\Phi(q)$ be the
cost of this chain. The derivatives $u_i'(q)$ decay exponentially as $i\to\pm\infty$, and the
derivatives of\/ $\mathsf c$ are bounded; hence the cost can be differentiated term by term
and the terms can be regrouped:
\[
 \Phi'(q)=\sum_i\bigl[\partial_w\mathsf c(u_{i-1},u_i)+\partial_u\mathsf c(u_i,u_{i+1})\bigr]
 \,u_i'(q)=p^+(u_{-1},q)-p^-(q,u_1)=f_u(q)-f_s(q) ,
\]
because the expression in the brackets is $p^+(u_{i-1},u_i)-p^-(u_i,u_{i+1})$, which
vanishes for $i\ne0$ since the two halves of the sequence are orbits. Thus $\Phi'=d$. The
function $\Phi$ has a minimum at $q=u_0$, where $d=0$, and $d'=0$ there by the tangency. If
$d''(u_0)\ne0$, the function $\Phi-\Phi(u_0)$ would have a zero of exactly the third order
at $u_0$ and would change its sign.
\end{proof}

\subsection{The centre near the old saddle}\label{ss:long-centre}
For $r=0$ the system \eqref{eq:long-system} is the product of the pendulum and of the
plane of the variables $(y,p)$, which consists of equilibria. The plane $\{X=0,v=0\}$ is
normally hyperbolic, and it persists.

\begin{lemma}[the centre and its leaves]\label{lem:centre-saddle}
Let $k\ge2$. There are positive numbers $\rho_1$, $r_0$, $\delta_0$ and $C$ such that for
$0\le r\le r_0$ and\/ $|\delta|\le\delta_0$ the following holds.
\begin{enumerate}[label=\textup{(\alph*)},leftmargin=*]
\item There is a function\/ $\mathsf z=\mathsf z(y,p)$ with values in the plane of
$(X,v)$, defined for $|p-p_*|\le\frac12|p_*|$, periodic in $y$ and of class $C^k$, such that
its graph $\mathcal M$ is invariant under \eqref{eq:long-system} in the direction of both
times as long as $p$ stays in this interval, contains every orbit which stays in the set
$\{|X|\le\rho_1,\ |p-p_*|\le\frac13|p_*|\}$ for all times, and
\[
 \|\mathsf z\|_{C^k}\le C\,r^2|\delta| .
\]
\item On $\mathcal M$ the function $g$ is equal to
$g_{\mathcal M}(y,p)=\frac D2\,p^2+\delta Z(y)+O(r^2\delta^2)$ in $C^k$.
\item There are a number $\rho_2\in(0,\rho_1]$ and functions $v_s$, $v_u$ of $(X,y,p)$,
defined for $|X|\le\rho_2$ and\/ $|p-p_*|\le\frac14|p_*|$, periodic in $y$ and of class
$C^k$ with norms bounded uniformly in $r$ and $\delta$, such that
\[
 \partial_Xv_s\le-0.995\,\lambda_s,\qquad\partial_Xv_u\ge0.995\,\lambda_s ,
\]
and the field of \eqref{eq:long-system} is tangent to the hypersurfaces $\{v=v_s\}$ and
$\{v=v_u\}$. Every orbit which starts on the first hypersurface stays in the set
$\{|X|\le\rho_1,\ |p-p_*|\le\frac13|p_*|\}$ for all positive times and is asymptotic in the
future to an orbit on $\mathcal M$; the values of $g$ on the two orbits coincide. The
function $g_s(X,y,p)=g(X,v_s(X,y,p),y,p)$ satisfies
\[
 \|g_s\|_{C^2}\le C,\qquad|\partial_pg_s-Dp|\le\tfrac1{10}\,b .
\]
The same holds for the second hypersurface, the negative times, and the function $g_u$.
\end{enumerate}
\end{lemma}

\begin{proof}
We write the system in the variables $y_\pm=\frac12(X\pm v/\lambda_s)$, in which the linear
part of the first two equations is $\dot y_\pm=\pm\lambda_sy_\pm$, and modify it outside
the set under consideration: the function\/ $\mathsf N(X)$ is multiplied by a cut-off
function which is equal to one for $|X|\le\rho_1$ and vanishes for $|X|\ge2\rho_1$, and in
the third equation $p$ is replaced by a bounded function of $p$ which coincides with $p$
for $|p-p_*|\le\frac12|p_*|$. We also replace the coefficient $r^2\delta$ of the force in
the second equation by an independent parameter $\mathsf e$. The parameters
$r,\delta,\mathsf e$ are regarded as additional central variables with zero velocity; to
have bounds on the whole space, we substitute for each of them a bounded function of it
which is the identity on the interval of the values under consideration. The modified
system has the form \eqref{eq:nh-system} with the central variables $c=(y,p)$ and these
parameters, and with $M=1$, $\mu=\lambda_s$. The derivative of its function $R$
with respect to the variables is bounded by $C(\rho_1+r_0+\delta_0+\sup|\mathsf e|)$, the
derivatives with respect to the parameters are bounded, and so are the higher derivatives.
We multiply the parameters by a small constant, after which the derivatives of $R$ with
respect to them are small as well. By Theorem~\ref{thm:graph} and
Remark~\ref{rem:graph-parameters}(2), with $k+1$ in place of $k$, for small $\rho_1$, $r_0$,
$\delta_0$ and\/ $|\mathsf e|$ the modified system has an invariant graph of class $C^{k+1}$
in $(y,p)$ and the parameters, with bounded derivatives. For $\mathsf e=0$ the plane
$\{X=v=0\}$ is invariant, so the graph is this plane; therefore the $C^k$ norm of the graph
as a function of $(y,p)$ is at most $C|\mathsf e|$. Putting $\mathsf e=r^2\delta$ we obtain
(a): an orbit which stays in the indicated set is an orbit of the modified system on which
$X$, and therefore also $v$, is bounded, and it lies on the graph by
Theorem~\ref{thm:graph}(b).

(b) On $\mathcal M$ we have $\frac{v^2}{2A}+V(X)=O(r^4\delta^2)$ and
$Z(y+bX)-Z(y)=O(r^2\delta)$, with the derivatives.

(c) By Theorem~\ref{thm:fibres}, applied to the modified system, every point of its
invariant graph is the base of a strong stable fibre, which consists of the points
$\mathsf W^s(c_0;\xi)$; here $c_0=(y,p)$ is the base and $\xi$ is the difference of the
coordinates $y_-$ of the point and of the base. The map $\mathsf W^s$ is of class $C^k$ in
$(c_0,\xi)$, with derivatives bounded on the set $\{|\xi|\le1\}$, and the derivatives in $\xi$
of the components $c$ and
$y_+$ of\/ $\mathsf W^s(c_0;\xi)-\mathsf W^s(c_0;0)$ are small with
$\rho_1+r_0+\delta_0$. Since this difference vanishes for $\xi=0$, its derivatives in $c_0$
are $O(|\xi|)$. Consequently there is $\rho_3>0$ such that the map
$(c_0,\xi)\mapsto(c,y_-)$ is a diffeomorphism of the set $\{|\xi|\le\rho_3\}$ onto a set
which contains $\{|y_-|\le\frac12\rho_3\}$, close to the identity in $C^1$, and the union
of the fibres is a graph $y_+=\mathsf w_s(y_-,y,p)$ with
$|\partial_{y_-}\mathsf w_s|\le10^{-3}$. Since $X=y_-+y_+$ and
$v=\lambda_s(y_+-y_-)$, this is a graph $v=v_s(X,y,p)$ over the set
$\{|X|\le\frac13\rho_3\}$, with
\[
 \partial_Xv_s=-\lambda_s\,\frac{1-\partial_{y_-}\mathsf w_s}{1+\partial_{y_-}\mathsf w_s}
 \le-0.995\,\lambda_s .
\]
The flow of the modified system maps fibres into fibres, by the uniqueness in
Theorem~\ref{thm:fibres}; hence its field is tangent to the graph, and for\/
$|X|\le\rho_1$, $|p-p_*|\le\frac12|p_*|$ it is the field of \eqref{eq:long-system}.

Let $\rho_2\le\frac1{100}\min(\rho_3,\rho_1,|p_*|)$, and consider a point of the graph with
$|X|\le\rho_2$ and\/ $|p-p_*|\le\frac14|p_*|$. Then $|\xi|\le2\rho_2$, and by
Theorem~\ref{thm:fibres}(a) the orbit $u(t)$ of this point in the modified system and the
orbit $V(t)$ of its base satisfy $|u(t)-V(t)|\le4\rho_2\,e^{-\lambda_st/2}$ for $t\ge0$. As
long as $V$ stays in the set $\{|p-p_*|\le\frac12|p_*|\}$, it is an orbit of
\eqref{eq:long-system} on $\mathcal M$; the function $g_{\mathcal M}$ is constant on it, and
by (b) the variable $p$ changes along it by $O(\delta)$. At $t=0$ the base differs from the
point by at most $4\rho_2\le0.04\,|p_*|$, so $|p-p_*|\le0.29\,|p_*|$ at $V(0)$. Hence $V$ stays
in the set $\{|p-p_*|\le0.29\,|p_*|+C\delta\}$ for all positive times, the orbit $u$ stays in
the set $\{|X|\le\rho_1,\ |p-p_*|\le0.33\,|p_*|+C\delta\}$, which is contained in
$\{|X|\le\rho_1,\ |p-p_*|\le\frac13|p_*|\}$ for small $\delta_0$, and both are orbits of
\eqref{eq:long-system}.
Since $g$ is constant on each of them and $u(t)-V(t)\to0$, the values of $g$ coincide. Thus
$g_s=g_{\mathcal M}\circ\pi_s$, where $\pi_s$ is the projection of the graph to
$\mathcal M$ along the fibres; $\pi_s$ is of class $C^k$ with bounded derivatives, and it is
close in $C^1$ to the map $(X,y,p)\mapsto(y,p)$ if $\rho_2$ is small. This gives the bounds
for $g_s$ by (b). The unstable fibres are treated in the same way.
\end{proof}

Let $r=r_c$ and let $g_P$ be the level of the cycle $P=P_{r_c}$. By
Proposition~\ref{prop:long-cycles}(a), $g_P=\frac{b^2}{2D}+O(r_c)$. By (b) the level set
$\{g_{\mathcal M}=g_P\}$ near $p=p_*$ is a closed curve $p=p_C(y)$ with
$|p_C-p_*|=O(r_c+\delta)$, invariant under the flow, on which
$\dot y=rD\,p<0$. It is a cycle, which we denote by $C_s$.

\begin{lemma}[the cycle $C_s$]\label{lem:cycle-C}
The cycle $C_s$ is simple, $X$ is bounded on it and $y$ decreases by one in a period; it is
hyperbolic in its level with positive multipliers, and it belongs to the analytic family of
the cycles $\{g_{\mathcal M}=g\}$, $g$ close to $g_P$, which has a twist. On $C_s$
\[
 |X|+|v|\le C\,r_c^2\,\delta,\qquad|p-p_*|\le C\,(r_c+\delta).
\]
Its stable and unstable manifolds in the level $g_P$ are, near $\mathcal M$, the sets
$\{v=v_s,\ g_s=g_P\}$ and $\{v=v_u,\ g_u=g_P\}$.
\end{lemma}

\begin{proof}
The first assertions follow from the form of the curve and of the flow on it; in particular
$y$ is strictly monotone on $C_s$, so $C_s$ crosses each section $\{y=\mathrm{const}\}$ once
in a period and is simple. The period is
$r^{-1}\int_0^1|Dp_g(y)|^{-1}dy$, where $p_g$ is the solution of $g_{\mathcal M}(y,p)=g$; its
derivative in $g$ does not vanish, because $\partial_gp_g=1/\partial_pg_{\mathcal M}$ has a
constant sign. The union of the strong stable fibres of the points of $C_s$ is a surface in
the level of $C_s$, by the equality of the values of $g$ on an orbit and on the orbit to
which it is asymptotic; near $\mathcal M$ it is the set $\{v=v_s,\ g_s=g_P\}$. In the level,
a transversal section to $C_s$ is two-dimensional. The return map of the section has the trace
of this surface as an invariant curve, on which it contracts at least like
$2e^{-\lambda_s\mathcal T/2}$, where $\mathcal T$ is the period, which is of order $1/r$;
in the same way it has an invariant curve on which it expands. The multipliers are positive: the flow maps fibres to
fibres continuously in the time, every fibre is a graph over the axis of $y_-$, and so the
orientation of the fibres given by this coordinate is preserved. The analyticity of the
family follows from the analyticity of the system: a cycle which is hyperbolic in its level
continues analytically in the level, and the continued cycles lie on $\mathcal M$ by
Lemma~\ref{lem:centre-saddle}(a).
\end{proof}

\subsection{The connections between \texorpdfstring{$P$}{P} and \texorpdfstring{$C_s$}{C}}
\label{ss:long-connections}
We now fix the number\/ $\mathsf a$ of the sections so that
$\mathsf a\le\min(\mathsf a_0,\rho_2)$, where $\mathsf a_0$ is the number of
Lemma~\ref{lem:bvp}, decreased in Lemma~\ref{lem:long-f}, and $\rho_2$ is the number of
Lemma~\ref{lem:centre-saddle}(c) for $k=2$. This is consistent with the order of the
choices: $\rho_1$, $\rho_2$ and the thresholds of Lemma~\ref{lem:centre-saddle} depend only on
the model, and not on $\mathsf a$ or on the numbers $r_0$, $\delta_0$ of
Sections~\ref{ss:long-bvp}--\ref{ss:long-minimum}, which are then taken for this $\mathsf a$
and decreased finitely many times below. Now on the
inner passages of Lemma~\ref{lem:bvp} with $|p_0-p_*|\le\frac15|p_*|$ the functions $v_s$,
$v_u$ of Lemma~\ref{lem:centre-saddle}(c) are defined. In this subsection $r=r_c$, so that
$\delta=\exp(-0.93\lambda_s/r)$, and $g=g_P$.

The trace on $\Sigma_+$ of the unstable manifold of $C_s$ is given by the equation
$g_u(\mathsf a,y,p)=g_P$. By Lemma~\ref{lem:centre-saddle}(c) it is a graph
$p=p^u_C(Y)$ over the angle $Y=y$, with a bounded second derivative; here and below the
index $C$ refers to the cycle $C_s$. The trace of the stable
manifold on $\Sigma_-$ is the graph $\{g_s(-\mathsf a,y,p)=g_P\}$; its image under the
inverse of the outer map, after the change of the lift, is a curve on $\Sigma_+$, which is
again a graph $p=p^s_C(Y)$ with a bounded second derivative, because the outer map is close
to the identity with its derivatives. These are the traces on $\Sigma_+$ of the unstable
manifold of $C_s$ and of the stable manifold of the copy of $C_s$ at the next saddle.

\begin{lemma}[comparison of the traces]\label{lem:traces}
Let\/ $\mathsf I_*$ be a sufficiently small interval around $Y_*$. For
$Y,Y'\in\mathsf I_*$, as functions of the two variables,
\begin{equation}\label{eq:traces}
\begin{split}
 \bigl\|p^-(Y,Y')-p^s_C(Y)\bigr\|_{C^1}+\bigl\|p^+(Y,Y')-p^u_C(Y')\bigr\|_{C^1}
 &\le C\,r^{-3}\exp\Bigl(-\frac{0.990025\,\lambda_s}{r}\Bigr)\\
 &=o(\delta)\qquad(\eta\to0).
\end{split}
\end{equation}
\end{lemma}

\begin{proof}
If\/ $\mathsf I_*$ is small, then by \eqref{eq:link-L} the inner passage of the link
$(Y,Y')$ takes a time $T=L/r$ with $L\ge0.995$. On this passage $|X|\le\mathsf a$ and
$p=p_*+O(r+\delta)$, so it lies in the domain of the functions $v_s$, $v_u$. Let
\[
 d_s(t)=v(t)-v_s\bigl(X(t),y(t),p(t)\bigr),\qquad d_u(t)=v(t)-v_u\bigl(X(t),y(t),p(t)\bigr).
\]
In \eqref{eq:long-system} only the first equation contains $v$. Since the graph of $v_s$ is
invariant, we get the exact linear equation
\[
 \dot d_s=\beta_s\,d_s,\qquad\beta_s=-\partial_Xv_s\ge0.995\,\lambda_s ,
\]
and similarly $\dot d_u=\beta_ud_u$ with $\beta_u\le-0.995\lambda_s$. Hence
\[
 d_s(0)=d_s(T)\,\exp\Bigl(-\int_0^T\beta_s\,dt\Bigr),\qquad
 d_u(T)=d_u(0)\,\exp\Bigl(\int_0^T\beta_u\,dt\Bigr),
\]
and both are at most $C\exp(-0.995^2\lambda_s/r)$. The derivatives with respect to
$(Y,Y')$ of the values $d_s(T)$, $d_u(0)$ and of the functions $\beta_s,\beta_u$ along the
passage, as functions of $t/T$, are bounded, and so is the derivative of $L$; this follows
from Lemmas~\ref{lem:links}(d), \ref{lem:bvp}(b) and~\ref{lem:centre-saddle}(c). The
derivative of the exponent is therefore $O(1/r)$, and
\[
 \|d_s(0)\|_{C^1}+\|d_u(T)\|_{C^1}\le C\,r^{-1}\exp\Bigl(-\frac{0.990025\,\lambda_s}r\Bigr).
\]
Consider the end of the link, the point of\/ $\Sigma_+$ with the coordinates
$(Y',p^+)$ and the velocity $v(T)$. The point of the graph of $v_u$ with the same
$(X,y,p)$ has the velocity $v(T)-d_u(T)$, hence
\[
 g_u(\mathsf a,Y',p^+)=g_P-\frac{d_u(T)\,\bigl(2v(T)-d_u(T)\bigr)}{2A\,r^2} .
\]
On the other hand $g_u(\mathsf a,Y',p^u_C(Y'))=g_P$. By Lemma~\ref{lem:centre-saddle}(c)
the function $g_u$ is bounded in $C^2$ and its derivative in $p$ is bounded away from zero;
hence the difference $p^+-p^u_C(Y')$ is bounded in $C^1$ by $Cr^{-2}$ times the norm of
$d_u(T)$. For the beginning of the link we argue in the same way at the initial point of
the inner passage on $\Sigma_-$, with $d_s(0)$ and $g_s$, and then apply the inverse of the
outer map, which is bounded with two derivatives. Finally,
$r^{-3}\exp(-0.990025\lambda_s/r)=o(\exp(-0.93\lambda_s/r))$ as $r=r_c\to0$.
\end{proof}

\begin{proposition}[the connections between $P$ and $C_s$]\label{prop:PC}
There is $\eta_2>0$ such that for $0<\eta\le\eta_2$, $r=r_c(\eta)$ and a suitable interval\/
$\mathsf I_*$ around $Y_*$ the following holds.
\begin{enumerate}[label=\textup{(\alph*)},leftmargin=*]
\item $p^u_C-p^s_C=\delta\,(\mathsf f+o(1))$ in $C^1(\mathsf I_*)$ as $\eta\to0$.
\item The stable and the unstable curve of the fixed point of the cycle $P$ on $\Sigma_+$
contain graphs $p=p^s_P(Y)$ and $p=p^u_P(Y)$ over\/ $\mathsf I_*$, and
\[
 p^s_P=p^s_C+o(\delta),\qquad p^u_P=p^u_C+o(\delta)\qquad\text{in }C^1(\mathsf I_*).
\]
\item The equations $p^u_P=p^s_C$ and $p^u_C=p^s_P$ have simple solutions in $\mathsf I_*$.
They are points of a connection from $P$ to $C_s$ and of a connection from $C_s$ to $P$, both
transverse in the level; here $C_s$ is considered modulo the shifts of the lift.
\end{enumerate}
\end{proposition}

The traces and their crossings are shown in Figure~\ref{fig:pc-traces}.

\input{figures/fig-pc-traces}

\begin{proof}
(a) On the diagonal, by \eqref{eq:traces} and Lemma~\ref{lem:links}(c),
$p^u_C(Y)-p^s_C(Y)=p^+(Y,Y)-p^-(Y,Y)+o(\delta)=\delta\,(\mathsf f(Y)+o(1))$ in $C^1$.

(b) By \eqref{eq:traces} and (a), for $Y_-,Y,Y_+\in\mathsf I_*$
\[
 \frac{p^+(Y_-,Y)-p^-(Y,Y_+)}{\delta}=\mathsf f(Y)+\mathsf e_1(Y_-,Y,Y_+),
\]
where $\mathsf e_1\to0$ in $C^1$ as $\eta\to0$. We take\/ $\mathsf I_*$ so small that\/
$\mathsf f'\ge\frac12\mathsf f'(Y_*)$ on it; then $\mathsf f$ has different signs at its
ends. For small $\eta$ the left-hand side has, for all $Y_\pm\in\mathsf I_*$, a unique zero
$Y=\psi(Y_-,Y_+)$ in $\mathsf I_*$, and
$|\partial_{Y_-}\psi|+|\partial_{Y_+}\psi|\le\frac12$. Moreover $\psi(m,m)=m$, because
$m\in\mathsf I_*$ and the cycle $P$ satisfies the equation.

For $Y_0\in\mathsf I_*$ consider the sequences $(Y_i)_{i\ge1}$ in $\mathsf I_*$ and the map
which sends such a sequence to the sequence $(\psi(Y_{i-1},Y_{i+1}))_{i\ge1}$. It is a
contraction in the uniform norm, with the constant $\frac12$. Its fixed point satisfies
$p^+(Y_{i-1},Y_i)=p^-(Y_i,Y_{i+1})$ for $i\ge1$, so the links $(Y_i,Y_{i+1})$, $i\ge0$, form
a half-orbit which begins at the point $(Y_0,p^-(Y_0,Y_1))$. Starting the iterations with the
constant sequence $m$, we see that after $j$ iterations only the first $j$ terms differ
from $m$; hence $|Y_i-m|\le C2^{-i}$, and the half-orbit tends to the fixed point of $P$, so
the point $(Y_0,p^-(Y_0,Y_1))$ lies on its stable curve. The fixed point of the contraction
depends on $Y_0$ differentiably, with a bounded derivative, because the map is of class
$C^1$ in the uniform norm. By \eqref{eq:traces},
\[
 p^s_P(Y_0):=p^-(Y_0,Y_1(Y_0))=p^s_C(Y_0)+o(\delta)
\]
in $C^1$. The unstable curve is obtained in the same way from the sequences
$(Y_i)_{i\le-1}$, with $p^u_P(Y_0)=p^+(Y_{-1}(Y_0),Y_0)$.

(c) By (a) and (b), $(p^u_P-p^s_C)/\delta$ and $(p^u_C-p^s_P)/\delta$ are equal to
$\mathsf f+o(1)$ in $C^1(\mathsf I_*)$, and $\mathsf f$ has a simple zero in
$\mathsf I_*$. A simple zero of the first function is a transversal intersection, in the
section $\Sigma_+$ of the level, of the unstable curve of $P$ with the trace of the stable
manifold of $C_s$; a simple zero of the second one is a transversal intersection of the trace
of the unstable manifold of $C_s$ with the stable curve of $P$.
\end{proof}

The second inequality in \eqref{eq:exponents} was used here: the error of the comparison of
the traces must be small with respect to $\delta$, while in
Proposition~\ref{prop:minimum} the twist had to be large with respect to $\delta$. Both
requirements are met by the choice \eqref{eq:rc}, but the first one only at the lower end
$r=r_c$ of the interval; accordingly, the connections with $C_s$ are obtained only for the
last cycle $P_{r_c}$.

\subsection{The junction with the rotations}\label{ss:long-junction}
For $\eta=0$ the first two equations of \eqref{eq:long-system} are those of the pendulum,
and the time in which it passes from $-\mathsf a$ to $\mathsf a$ is a decreasing function
of its energy $e>0$, which tends to infinity as $e\to0$. Let $e_{\mathrm{in}}(r)$ be the
energy for which this time is $1/r$. It is an increasing function of $r$, and
$e_{\mathrm{in}}(r)\to0$ as $r\to0$. We decrease $r_0$ so that $e_{\mathrm{in}}(r_0)<e_*$
in the case $D<0$, and put
\[
 e_\flat=e_{\mathrm{in}}\bigl(\tfrac34r_0\bigr).
\]

\begin{lemma}[junction]\label{lem:junction}
There is $\eta_3>0$ such that for $0<\eta\le\eta_3$ and $\frac12r_0\le r\le r_0$ the cycle
$P_r$ is one of the regular rotations $\gamma^1(e)$ of
Proposition~\textup{\ref{prop:regular}}, with $e=e_{\mathrm{in}}(r)+O(\eta)$. Consequently
the family $P_r$, $r_c\le r\le r_0$, and the family $\gamma^1(e)$, $e\ge e_\flat$, of
Proposition~\textup{\ref{prop:rotations}} form one analytic family of cycles.
\end{lemma}

\begin{proof}
For $r$ in the compact interval $[\frac12r_0,r_0]$ the time $1/r$ is bounded, the cycle
$P_r$ depends analytically on $\delta$ up to $\delta=0$, and for $\delta=0$ it is an orbit
of the unperturbed system which closes after one turn of $X$ with $z$ returning to its
value, that is, a cycle of the branch \eqref{eq:branch}, with the energy
$e_{\mathrm{in}}(r)$ of the pendulum. Hence for small $\eta$ its point on the section
$\{x=0\}$ is a fixed point of the return map $\mathcal P^1_{\mathcal E}$ of its level,
which lies in a small neighbourhood of the circle $J=J_0(e)$. By
Lemma~\ref{lem:return}(b), at a fixed point $a_2=0$, so as $\eta\to0$ its angle tends to a
critical point of\/ $\bar Z_e$. By Proposition~\ref{prop:long-cycles}(b) the cycle is
hyperbolic with positive multipliers, so that $\det(D\mathcal P-\id)<0$; by the formula for
this determinant in the proof of Proposition~\ref{prop:regular}, the critical point is the
one selected by \eqref{eq:choice-of-extremum}. By the uniqueness in
Proposition~\ref{prop:regular}(a), $P_r$ is the regular rotation of its level. The levels of
the cycles $P_r$ with $\frac12r_0\le r\le r_0$ cover, for small $\eta$, a neighbourhood of
the level of $\gamma^1(e_\flat)$, and both families are parametrized by the level.
\end{proof}

We summarize the results of this section.

\begin{proposition}[the rotations below the mark and the cycle $C_s$]\label{prop:long-summary}
Let\/ $\Psi=0$ and $\sigma=\pm1$. There are $r_0>0$, the mark $e_\flat>0$ and $\eta_4>0$ such
that for $0<\eta\le\eta_4$, with $r_c=r_c(\eta)$:
\begin{enumerate}[label=\textup{(\alph*)},leftmargin=*]
\item the cycles $P_r$, $r_c\le r\le r_0$, form an analytic family of simple cycles with the
winding $(\sigma,0)$, hyperbolic in their levels with positive multipliers, which is
parametrized by the level, has a twist, and continues the family $\gamma^\sigma(e)$,
$e\ge e_\flat$; the level of $P_r$ is $r^2(\frac{b^2}{2D}+O(r))$;
\item for every $r\in[r_c,r_0]$ the cycle $P_r$ has a homoclinic orbit which is given by a
chain of the minimal cost, and Lemma~\textup{\ref{lem:tangent-minimum}} holds for it;
\item in the level of $P=P_{r_c}$ there is the cycle $C_s$ of
Lemma~\textup{\ref{lem:cycle-C}}, and there are a connection from $P$ to $C_s$ and a
connection from $C_s$ to $P$, transverse in the level.
\end{enumerate}
In the original variables the winding of $C_s$ is $(0,-\sigma\sign b)$, and the estimates
\eqref{eq:active-saddle-end} hold on it.
\end{proposition}

\begin{proof}
For $\sigma=1$ and $0<b<\frac18$ the assertions (a)--(c) are
Proposition~\ref{prop:long-cycles}, Lemma~\ref{lem:junction},
Proposition~\ref{prop:minimum} and Proposition~\ref{prop:PC}. The general case is reduced
to this one by the reflections of Section~\ref{ss:long-coordinates}: first
$(x,I)\mapsto(\sigma x,\sigma I)$, and then $(z,J)\mapsto(\sigma'z,\sigma'J)$ with
$\sigma'=\sign(\sigma b)$. They give two models, with the potentials $V(x)$ and $V(-x)$ and
with $|b|$ in place of $b$. The numbers $\mathsf a$, $r_0$, $\delta_0$ and the thresholds
$\eta_2$, $\eta_3$, $\eta_4$ are taken common to the two models, that is, each of them is the
smaller of its two values, and $\mathsf a\le\rho_2$ for both. The mark
$e_\flat=e_{\mathrm{in}}(\frac34r_0)$ is then the same for both models, because the time in
which the pendulum with a given energy passes from $-\mathsf a$ to $\mathsf a$ is the same for
$V(x)$ and $V(-x)$; so are $T(e)$ and $e_*$. On $C_s$ in the reflected variables $y$ decreases by one in a
period while $X$ is bounded, so the winding is $(0,-1)$, that is, $(0,-\sigma')$ in the
original variables; $J=rp$ with $p$ close to $-|b|/D$, which becomes $-\sigma b/D$ after
the second reflection; and $|x|+|I+bJ|=|X|+|v|/A\le Cr_c^2\delta$.
\end{proof}

\section{The correction}\label{sec:correction}

In Sections~\ref{sec:active} and~\ref{sec:longpass} the cycles of the model of two active
angles were constructed for\/ $\Psi=0$, together with windows in which their invariant
manifolds meet. The intersections found there need not be transversal. In this section we
show that the multiple intersections disappear after the addition of a correction $\Psi$,
which is a trigonometric polynomial with almost arbitrary small coefficients; then we lift
the results to the coverings of the torus and complete the proof of
Theorem~\ref{thm:active}.

\subsection{The setting}\label{ss:corr-setting}
The data $A,b,D,V$ of the model are fixed. We fix the numbers $\mathsf a$, $r_0$ and the mark
$e_\flat$ of Section~\ref{sec:longpass}, and the numbers $\ell_\pm$, $\epsilon_\ell$ and the
windows of Proposition~\ref{prop:rotations} for this mark. Let $\eta_0>0$ be less than the
threshold $\eta_1$ of Proposition~\ref{prop:rotations} for\/ $\Psi=0$, than the threshold
$\eta_4$ of Proposition~\ref{prop:long-summary}, and than $\frac14\max|V|$; further
conditions of smallness will be imposed on $\eta_0$ below, all of them depending only on the
model. We fix a strength $\eta\in(0,\eta_0]$ and a cut $e_{\mathrm{cut}}\ge e_1$, where
$e_1$ is the number of Proposition~\ref{prop:rotations}(d). Let\/ $\mathsf H_0$ be the
Hamiltonian \eqref{eq:active-H} with\/ $\Psi=0$.

A \emph{correction} is a function on $\T^2$ of class $C^8$, and its size is its norm in
$C^8$. A \emph{family of corrections} is a family of Hamiltonians
\[
 \mathsf H_\theta=\mathsf H_0+U_\theta,\qquad U_\theta=\sum_{j=1}^m\theta_j\,U_j(x,z),
 \qquad\theta\in\R^m,
\]
where $U_j$ are functions on $\T^2$ with $\|U_j\|_{C^8}\le1$; we put
\[
 |\theta|=\|U_\theta\|_{C^8} .
\]
This is a seminorm on $\R^m$, and a norm if the functions $U_j$ are linearly independent, as
they are for the families defined by the bases of the spaces $\mathfrak T_{\mathsf S}$ below.
All the thresholds below, that is, the bounds for\/ $|\theta|$, the charts and the number
$i_0$, depend on $\eta$ and $e_{\mathrm{cut}}$, but neither on the functions $U_j$ nor on
their number $m$: the constructions use only a bound for the size of the correction and
bounds for the derivatives of the Hamiltonians of orders at most $8$. The bounds for the
derivatives with respect to $\theta$ of the functions constructed below are uniform for
each of the partial derivatives. For a finite set\/
$\mathsf S\subset\Z^2$ we denote by $\mathfrak T_{\mathsf S}$ the space of the real
trigonometric polynomials with the spectrum in $\mathsf S\cup(-\mathsf S)$. A basis of this
space, suitably normalized, defines a family of corrections; then $\theta$ is the vector of
the coefficients of the polynomial up to constant factors, and\/ $|\theta|$ is bounded by
a constant, depending on\/ $\mathsf S$, times the largest coefficient.

For $\theta=0$ we have the following families of cycles, for each $\sigma=\pm1$. Let
$\mathcal E_P$ be the level of the cycle $P=P_{r_c}$ of
Proposition~\ref{prop:long-summary}, let $\mathcal E_{\mathrm{cut}}=\mathcal E_0(e_{\mathrm{cut}})$,
and, if $D<0$, let $\mathcal E_t=\mathcal E_*+\ell_-\eta^{2/3}$. If $D>0$, the cycles $P_r$,
$r_c\le r\le r_0$, and $\gamma^\sigma(e)$, $e_\flat\le e\le e_{\mathrm{cut}}$, form one
family, whose levels fill the interval $[\mathcal E_P,\mathcal E_{\mathrm{cut}}]$. If
$D<0$, the cycles $P_r$ and $\gamma^\sigma(e)$, $e_\flat\le e\le e_-$, form the \emph{inner}
family, with the levels in $[\mathcal E_t,\mathcal E_P]$, and the cycles $\gamma^\sigma(e)$,
$e_+\le e\le e_{\mathrm{cut}}$, form the \emph{outer} family, with the levels in
$[\mathcal E_t,\mathcal E_{\mathrm{cut}}]$. Indeed, by
Proposition~\ref{prop:long-cycles} the level of $P_r$ is $r^2(\frac{b^2}{2D}+O(r))$, a
monotone function of $r$ with the sign of $D$, and $\mathcal E_0$ is monotone on each part
of the branch by Lemma~\ref{lem:branch}; for small $\eta_0$ we have
$\mathcal E_*+\ell_+\eta^{2/3}<\mathcal E_P<0$ in the case $D<0$. By
Propositions~\ref{prop:rotations} and~\ref{prop:long-summary} each family is analytic, is
parametrized by the level and has a twist, and its cycles are simple, have the winding
$(\sigma,0)$ and are hyperbolic in their levels with positive multipliers. We write
$\gamma(\mathcal E)$ for the cycle of the level $\mathcal E$ of a family, and
$\mathcal I$ for the interval of its levels.

\begin{lemma}[continuation]\label{lem:corr-cycles}
There is $\varrho_1>0$ such that for every family of corrections and\/
$|\theta|\le\varrho_1$ the following holds.
\begin{enumerate}[label=\textup{(\alph*)},leftmargin=*]
\item Every cycle $\gamma(\mathcal E)$, $\mathcal E\in\mathcal I$, of each of the families
continues to a cycle $\gamma_\theta(\mathcal E)$ of the level $\mathcal E$ of\/
$\mathsf H_\theta$, which depends on $(\mathcal E,\theta)$ continuously with its
derivatives of the first order, and analytically on $\mathcal E$ if the functions $U_j$ are
analytic. The cycles $\gamma_\theta(\mathcal E)$ are simple, have the winding
$(\sigma,0)$, are hyperbolic in their levels with positive multipliers, and their period
$\mathcal T_\theta(\mathcal E)$ satisfies $\partial_{\mathcal E}\mathcal T_\theta\ne0$.
\item Let $\mathcal I_C$ be a compact interval which contains $\mathcal E_P$ in its interior
and is so small that the cycles of the analytic family of Lemma~\textup{\ref{lem:cycle-C}}
which contains $C_s=C_s^\sigma$ \textup{(}Proposition~\textup{\ref{prop:long-summary})}, with
the levels in $\mathcal I_C$, are hyperbolic in their levels with positive multipliers. These
cycles continue to cycles of the same levels of\/ $\mathsf H_\theta$, which have the
properties listed in \textup{(a)}, with the winding $(0,-\sigma\sign b)$ in place of
$(\sigma,0)$; in particular they form a family with a twist. We denote by $C_{s,\theta}$ the
continuation of $C_s$, a cycle of the level $\mathcal E_P$. There are a connection from
$\gamma_\theta(\mathcal E_P)$ to $C_{s,\theta}$ and a connection from $C_{s,\theta}$ to
$\gamma_\theta(\mathcal E_P)$, both transverse in the level.
\end{enumerate}
\end{lemma}

\begin{proof}
A cycle which is hyperbolic in its level corresponds to a fixed point of the return map of
a section of the level, at which the derivative of the map has no eigenvalue one. By the
implicit function theorem it continues in the level and in $\theta$. The ranges of the
levels are compact, and the properties listed in (a) are expressed by strict inequalities,
which hold for $\theta=0$; the continued cycles are fixed points of the return maps of the
same sections, which they cross once in a period, so they are simple. The same
argument applies to the compact family of the cycles of Lemma~\ref{lem:cycle-C} with the
levels in $\mathcal I_C$, which gives the first assertions of (b). The transversal
intersections of (b) persist, because the
invariant manifolds of a hyperbolic cycle depend continuously in $C^1$ on the system, on
compact parts.
\end{proof}

\subsection{Charts}\label{ss:corr-charts}
We describe the intersections of the invariant manifolds in the variables $(z,J)$ on a
section of a level. A \emph{chart} consists of a sign $\sigma$, a number $x_0$, a compact
interval\/ $\mathsf I$ in the lift of the angle $z$, the \emph{window}, a compact interval
$\mathcal I'$ of levels, a number $\varrho>0$, and two functions
\[
 J=f_u(z,\mathcal E,\theta),\qquad J=f_s(z,\mathcal E,\theta),
\]
defined for every family of corrections on a neighbourhood of the set\/
$\mathsf I\times\mathcal I'\times\{|\theta|\le\varrho\}$ and of class $C^3$ there, with
derivatives bounded by a constant which does not depend on the family, with the following
property. For every $(\mathcal E,\theta)$ the points of the level $\mathcal E$
of\/ $\mathsf H_\theta$ with $x=x_0$, $\sigma\dot x>0$, $z\in\mathsf I$ and
$J=f_u(z,\mathcal E,\theta)$ form an arc of the unstable manifold of a cycle
$\gamma_1=\gamma_1(\mathcal E,\theta)$, and those with $J=f_s(z,\mathcal E,\theta)$ form an
arc of the stable manifold of a cycle $\gamma_2=\gamma_2(\mathcal E,\theta)$; both cycles
lie in the level $\mathcal E$, are hyperbolic in it and depend continuously on
$(\mathcal E,\theta)$. Moreover, each of the two arcs is the image, under the flow of\/
$\mathsf H_\theta$ during a time which is bounded on the chart, of an arc of the local
unstable, respectively stable, manifold of the cycle in a neighbourhood of it which is
independent of $\theta$. The function
\[
 d=f_u-f_s
\]
is the \emph{splitting function} of the chart. A zero of $d(\cdot,\mathcal E,\theta)$ is a
point of an orbit which is asymptotic to $\gamma_1$ in the past and to $\gamma_2$ in the
future, and if the zero is simple, the two manifolds are transverse in the level along this
orbit. A \emph{triple zero} is a point $(z,\mathcal E,\theta)$ of the chart at which
\begin{equation}\label{eq:triple}
 d=\partial_zd=\partial_z^2d=0 .
\end{equation}
The windows of Sections~\ref{sec:active} and~\ref{sec:longpass} were described in other
coordinates on the sections: the abscissa was $z$ or $-z$ up to a shift, and the ordinate
was related to $J$ by an affine change with a constant factor, depending on the level. Such
changes multiply the three functions in \eqref{eq:triple} by an invertible triangular
matrix, so the triple zeros do not depend on the choice among these coordinates. The
exchange of the stable and the unstable manifolds, which was used at the turning point for
$a_*<0$, changes the sign of $d$.

\begin{lemma}[loop charts and turn charts]\label{lem:charts}
There are $\varrho_2\in(0,\varrho_1]$ and finitely many charts with $\varrho=\varrho_2$ which
have the following properties, for each $\sigma$.
\begin{enumerate}[label=\textup{(\alph*)},leftmargin=*]
\item \emph{Loop charts.} In each of them $\gamma_1=\gamma_2=\gamma_\theta(\mathcal E)$ is the
cycle of one of the families. The intervals $\mathcal I'$ of the loop charts of a family
cover the levels of its cycles $\gamma^\sigma(e)$, $e\ge e_\flat$. For every
$(\mathcal E,\theta)$ in a loop chart the function $d(\cdot,\mathcal E,\theta)$ has a zero in
the window, and if no zero of it in the window is a triple zero, it has a simple zero
there.
\item \emph{Turn charts.} If $D<0$, there are two of them, with
$\mathcal I'=[\mathcal E_*+(\ell_0-\epsilon_\ell)\eta^{2/3},
\mathcal E_*+(\ell_0+\epsilon_\ell)\eta^{2/3}]$. In one of them $\gamma_1$ is the cycle of the
inner family and $\gamma_2$ the cycle of the outer family, in the other one the roles are
exchanged. In both, $\partial_{\mathcal E}d\ne0$, and for every $z$ in the window and every
$\theta$ the function $d$ has opposite signs at the two ends of\/ $\mathcal I'$.
\item In all these charts $\sigma\dot x>0$ at all times on the cycles, on the past
half-orbits of the points of the unstable arcs and on the future half-orbits of the points
of the stable arcs; in particular, on the whole orbit of a common point of the two arcs.
\end{enumerate}
\end{lemma}

\begin{proof}
For $\theta=0$ these are the assertions (b) and (c) of Proposition~\ref{prop:rotations},
with the level in place of the label $e$ or of the number $\ell$. The arcs in the windows of
that proposition are images of the local invariant curves of hyperbolic fixed points under
a number of iterations of the return maps of Section~\ref{ss:active-return} which is
bounded for the fixed $\eta$. For a family of corrections these maps are of class $C^7$ in
the point, the level and $\theta$, so the fixed points and, by Theorem~\ref{thm:maps} with
the parameters included in the central variables, the local invariant curves are of class
$C^3$ in all the variables, with bounds which depend only on the bounds for the derivatives
of the maps; so are their images. The conclusions of (a) were obtained from
Lemma~\ref{lem:splitting}, whose hypotheses are strict inequalities for the map and for the
two arcs on a window; they hold on a neighbourhood of every level and for small
$\theta$, with a slightly smaller window. Similarly, the inequalities of (b) hold for
$\theta=0$ by Proposition~\ref{prop:turn-links}(b) and persist. By the compactness of the
ranges of the levels finitely many charts suffice. The half-orbits in question pass through
the sections $\{x=0\}$ at points where the return maps of Section~\ref{ss:active-return} are
defined, which gives (c).
\end{proof}

\subsection{The rank of the variations}\label{ss:corr-rank}
We show that a correction supported near one passage of an orbit moves the first three
terms of the expansion of a splitting function independently. The argument uses only the
form of the kinetic energy. Let
\[
 U_\eta(x,z)=V(x)+\eta\,Z(z),\qquad
 \mathsf q(s)=\frac{D+A\,(s-b)^2}{AD},
\]
and let $\pi$ be the projection of the phase space to the torus of the angles.

\begin{lemma}[recovery of the velocity]\label{lem:velocity}
Let two orbits of the same level $\mathcal E$ of\/ $\mathsf H_0$ pass over a curve
$z=\zeta(x)$, $x\in(x_1,x_2)$, with the same sign of $\dot x$: each of them has an arc,
described in an interval of time on which $\dot x$ does not vanish, whose projection is
this curve. If $\mathcal E-U_\eta\ne0$ at some point of the curve, the two orbits coincide.
\end{lemma}

\begin{proof}
The velocities and the momenta are related by $(\dot x,\dot z)=(I,J)\,\mathsf B$, where\/
$\mathsf B$ is the matrix of the kinetic energy, with the rows $(A,Ab)$ and $(Ab,C)$ and
with the determinant $AD\ne0$. On an orbit which passes over the curve,
$\dot z=\zeta'(x)\,\dot x$, and the conservation of the energy gives
\[
 \tfrac12\,\dot x^2\;\mathsf q\bigl(\zeta'(x)\bigr)=\mathcal E-U_\eta\bigl(x,\zeta(x)\bigr),
\]
because $(1,s)\,\mathsf B^{-1}(1,s)^t=\mathsf q(s)$. At a point where the right-hand side
does not vanish this relation and the sign of $\dot x$ determine $\dot x$, hence the
velocity and the momenta. Thus the two orbits have a common point in the phase space.
\end{proof}

Consider a chart at $\theta=0$, a level $\mathcal E$ in it and a zero $z_*$ of
$d(\cdot,\mathcal E,0)$. Let $\Gamma(t)$ be the orbit of\/ $\mathsf H_0$ through the
corresponding point of the section, $x(\Gamma(0))=x_0$; it is asymptotic to
$\gamma_1=\gamma_1(\mathcal E,0)$ in the past and to $\gamma_2$ in the future. We make the
following assumptions.
\begin{enumerate}[label=\textup{(Vc\arabic*)},leftmargin=*]
\item\label{V1} The orbit\/ $\Gamma$ is not periodic.
\item\label{V2} There is a set\/ $\mathsf X\subset\T$, a closed interval or the whole circle,
such that $\sigma\dot x>0$ at all the points of\/ $\Gamma$, $\gamma_1$ and $\gamma_2$ which
lie over\/ $\mathsf X$, the orbit\/ $\Gamma$ passes over an interval of\/ $\mathsf X$ at
some negative times, and on this passage $\mathcal E-U_\eta$ does not vanish identically.
\end{enumerate}

\begin{lemma}[the tube]\label{lem:tube}
Under the assumptions \ref{V1}, \ref{V2} there are times $t_1<t_2<0$, an interval
$[x_1,x_2]\subset\mathsf X$, a function $\zeta$ on it and a number $\rho>0$ such that the
projection of\/ $\Gamma([t_1,t_2])$ is the curve $z=\zeta(x)$, $x_1\le x\le x_2$, the
function $\mathcal E-U_\eta$ does not vanish on the closure of the tube
\[
 \mathsf U=\{(x,z):\ x_1<x<x_2,\ |z-\zeta(x)|<\rho\},
\]
and this closure does not meet the projections of $\gamma_1$ and $\gamma_2$, nor the points
$\pi\Gamma(t)$ with $t\notin[t_1,t_2]$.
\end{lemma}

\begin{proof}
By \ref{V2} there are an interval $[x_1',x_2']\subset\mathsf X$ and a negative time interval
on which\/ $\Gamma$ passes over it along a curve $z=\zeta(x)$ on which
$\mathcal E-U_\eta\ne0$. Over $[x_1',x_2']$ the projection of each of the cycles $\gamma_1$,
$\gamma_2$ consists of finitely many curves which are graphs of functions of $x$, since
$\sigma\dot x>0$ there. The set of the points $x$ at which the value of one of these
functions is $\zeta(x)$ is closed. It has no interior points: otherwise, by
Lemma~\ref{lem:velocity}, $\Gamma$ would coincide with one of the cycles, contrary to
\ref{V1}. Hence there is an interval $[x_1'',x_2'']\subset[x_1',x_2']$ over which the curve
$z=\zeta(x)$ is at a positive distance from the projections of the cycles. Since\/ $\Gamma$
is asymptotic to the cycles, there is $T_\infty$ such that the points $\pi\Gamma(t)$ with
$|t|\ge T_\infty$ are at a positive distance from this part of the curve. The part of\/
$\Gamma$ with $|t|\le T_\infty$ passes over $[x_1'',x_2'']$ finitely many times, each time
along the graph of a function of $x$. For every passage other than the chosen one the set
of the points $x$ at which this function is equal to $\zeta(x)$ is closed and has no
interior points, because otherwise $\Gamma(t)=\Gamma(t')$ for some $t\ne t'$ by
Lemma~\ref{lem:velocity}, and\/ $\Gamma$ would be periodic. We take $[x_1,x_2]$ in the
complement of these sets and a small $\rho$.
\end{proof}

\begin{lemma}[rank three]\label{lem:rank}
Under the assumptions \ref{V1}, \ref{V2} there are three functions
$W_j\in C^\infty(\T^2)$ such that for the family of corrections\/
$\mathsf H_0+\sum_j\theta_jW_j$ the splitting function of the chart satisfies
\begin{equation}\label{eq:rank}
 \det\Bigl(\partial_{\theta_j}\partial_z^{\,i-1}d\,(z_*,\mathcal E,0)\Bigr)_{i,j=1,2,3}\ne0 .
\end{equation}
\end{lemma}

\begin{proof}
Let $t_1,t_2$, $\zeta$ and\/ $\mathsf U$ be as in Lemma~\ref{lem:tube}. The orbits of the
unstable manifold of $\gamma_1$ which pass through the points $(z,f_u(z,\mathcal E,0))$ of
the section, with $z$ close to $z_*$, are close to\/ $\Gamma$ uniformly on the half-line of
the negative times, because the arc of the chart is the image of a part of the local
unstable manifold under the flow during a bounded time. Hence for $z$ close to $z_*$ such an
orbit passes over $(x_1,x_2)$ once near the time interval $[t_1,t_2]$, along a curve
$z'=\zeta(x;z)$ with $\zeta(\cdot\,;z_*)=\zeta$, and does not meet the tube at other
negative times, if $\rho$ is replaced by a smaller number. In the same way, the orbits of
the stable manifold of $\gamma_2$ through the points $(z,f_s(z,\mathcal E,0))$ do not meet
the tube at positive times.

In the definition of the chart the neighbourhoods of the cycles in which the local
manifolds are taken may be decreased, with larger times of the flow. Since the closure of
the tube does not meet the cycles, we may assume that it does not meet these
neighbourhoods either. Let $W$ be a smooth function with the support in the tube, and
consider the Hamiltonians $\mathsf H_0+\varepsilon W$. The cycles $\gamma_1,\gamma_2$ and
their local invariant manifolds in the chosen neighbourhoods do not depend on
$\varepsilon$, and the level is fixed. The half-orbits of the stable arc do not meet the
support of $W$, so they are half-orbits of all these Hamiltonians, and $f_s$ does not depend
on $\varepsilon$ near $z_*$. The unstable arc of the chart for the Hamiltonian\/
$\mathsf H_0+\varepsilon W$ is the image of the same arc of the local unstable manifold
under the flow of this Hamiltonian. Hence it is obtained as follows: the orbits of the
unperturbed arc are followed up to a time $t_0<t_1$ at which they have not yet met the
tube, and then the flow of\/ $\mathsf H_0+\varepsilon W$ is applied. This is a family of
leaves in the sense of
Section~\ref{ss:variation}, with two angles and one parameter. By
Corollary~\ref{cor:variation}, applied to the section $\{x=x_0\}$ with $q'=z$ and $p'=J$,
for $z$ close to $z_*$
\[
 \partial_\varepsilon d(z,\mathcal E,\varepsilon)\big|_{\varepsilon=0}
 =\partial_\varepsilon f_u=-\partial_zF_W(z),\qquad
 F_W(z)=\int_{x_1}^{x_2}W\bigl(x,\zeta(x;z)\bigr)\,\frac{dx}{|\dot x(x;z)|},
\]
where $\dot x(x;z)$ is the velocity of $x$ on the orbit over the point $x$; we have used
the variable $x$ in place of the time on the passage through the tube.

Let $\zeta_1(x)=\partial_z\zeta(x;z)$ at $z=z_*$. This function does not vanish identically
on any interval. Indeed, suppose that it does. Then on this interval the derivatives with
respect to $z$ of the position and of the slope of the curve vanish, and by the relation in
the proof of Lemma~\ref{lem:velocity}, in which $\mathcal E-U_\eta\ne0$ and therefore\/
$\mathsf q\ne0$, the derivative of the velocity vanishes as well. Thus the derivative with
respect to $z$ of the point of the leaf over a fixed $x$ would vanish; but this derivative
is a vector tangent to the unstable manifold and transversal to the flow, because the
manifold is an immersed surface which contains the arc of the chart as a transversal
curve. Decreasing the interval $[x_1,x_2]$ we may assume that $\zeta_1$ has no zeros on
it.

Let $\chi\ge0$ be a smooth function on $\R$ with the support in $(x_1,x_2)$, not identically
zero, and let $\omega$ be a smooth function which is equal to one near the origin and
vanishes outside $(-\rho,\rho)$. We put
\[
 W_j(x,z)=\chi(x)\,\omega\bigl(z-\zeta(x)\bigr)\,\frac{(z-\zeta(x))^j}{j!},\qquad j=1,2,3 ,
\]
in the tube, and $W_j=0$ outside it. For $z$ close to $z_*$ we have
$W_j(x,\zeta(x;z))=\chi(x)\,(\zeta(x;z)-\zeta(x))^j/j!$, and the difference
$\zeta(x;z)-\zeta(x)$ vanishes at $z=z_*$, where its derivative in $z$ is $\zeta_1(x)$.
Hence
\[
 \partial_z^{\,i}F_{W_j}(z_*)=0\quad(1\le i<j),\qquad
 \partial_z^{\,j}F_{W_j}(z_*)=\int_{x_1}^{x_2}\chi(x)\,\zeta_1(x)^j\,\frac{dx}{|\dot x(x;z_*)|}
 \ne0 .
\]
The matrix in \eqref{eq:rank} has the entries $-\partial_z^{\,i}F_{W_j}(z_*)$; it is
triangular with nonzero diagonal entries.
\end{proof}

The derivative in \eqref{eq:rank} depends on the direction of the correction continuously
in the norm of $C^8$. Indeed, for a family of corrections with two functions $U_1,U_2$ the
functions $\partial_z^{\,i}d$, $i\le2$, are of class $C^1$ in $\theta$ with bounds which do
not depend on $U_1,U_2$. Hence the derivative at $\theta=0$ in the direction of a function
$U$ is additive and homogeneous in $U$ and is bounded on the unit ball of $C^8$: it is a
linear map
\begin{equation}\label{eq:functional}
 \mathsf D_{z,\mathcal E}:\ C^8(\T^2)\longrightarrow\R^3,\qquad
 U\longmapsto\partial_\varepsilon\bigl(d,\partial_zd,\partial_z^2d\bigr)
 (z,\mathcal E)\big|_{\varepsilon=0}\ \ \text{for }\mathsf H_0+\varepsilon U ,
\end{equation}
whose norm is bounded uniformly with respect to the point $(z,\mathcal E)$ of the chart, and
for a fixed $U$ it depends continuously on this point. Consequently, if the determinant
\eqref{eq:rank} with given functions $W_j$ does not vanish on a compact subset of a chart,
the same is true for all the functions which are sufficiently close to them in $C^8$, in
particular for suitable trigonometric polynomials.

\subsection{The long rotations and their minimizers}\label{ss:corr-minimizers}
For the cycles $P_r$ the homoclinic orbits were obtained from chains of the minimal cost,
which need not depend continuously on the level. We describe the limits of the tangent
ones. We use the variables of Section~\ref{sec:longpass}; recall that they differ from
the original ones by reflections. For $\theta=0$ the level of $P_r$ is a monotone function
of $r\in[r_c,r_0]$; let $\mathcal I_P$ be the interval of its values, and $r(\mathcal E)$ the
inverse function. For a family of corrections we consider the level $\mathcal E$ of\/
$\mathsf H_\theta$ with the sections $\Sigma_\pm$ and the coordinates $(Y,p)$,
$J=r(\mathcal E)\,p$, as before.

\begin{lemma}[persistence of the links]\label{lem:corr-links}
There is $\varrho_3\in(0,\varrho_2]$ such that for every family of corrections,
$|\theta|\le\varrho_3$ and $\mathcal E\in\mathcal I_P$ the following holds.
\begin{enumerate}[label=\textup{(\alph*)},leftmargin=*]
\item For\/ $|Y'-Y|\le\mathsf d_0$ the link of Lemma~\textup{\ref{lem:links}} continues to a
link of the level $\mathcal E$ of\/ $\mathsf H_\theta$. The corresponding functions $p^\pm$
and\/ $\mathsf S$ are of class $C^6$ in $(Y,Y',\mathcal E,\theta)$, and
\[
 d\mathsf S=p^+dY'-p^-dY,\qquad-\partial_Y\partial_{Y'}\mathsf S>0 .
\]
\item The function $Y\mapsto\mathsf S(Y,Y)$ has two critical points in a period, a
nondegenerate minimum $m=m(\mathcal E,\theta)$ and a nondegenerate maximum. The point
$(m,p^-(m,m))$ is the point of the cycle $\gamma_\theta(\mathcal E)$ on $\Sigma_+$.
\item Proposition~\textup{\ref{prop:minimum}} and Lemma~\textup{\ref{lem:tangent-minimum}}
hold for the level $\mathcal E$ of\/ $\mathsf H_\theta$.
\end{enumerate}
\end{lemma}

\begin{proof}
For the fixed $\eta$ the links with $r\in[r_c,r_0]$ are orbit segments of bounded lengths
with the ends on sections which are transversal to the flow, and by Lemma~\ref{lem:links}
they are nondegenerate solutions of the equations which express the level and the angles of
the two ends: the Jacobian\/ $\mathsf Q$ does not vanish. Hence they continue in $\theta$,
with the smoothness of the flow. The first relation of (a) is proved as in
Lemma~\ref{lem:links}(a). The inequality of (a) and the assertions about the critical
points in (b) are strict inequalities on compact sets, which hold for $\theta=0$. A critical
point of\/ $\mathsf S(Y,Y)$ is a fixed point of the map of the links, that is, a cycle of
the level $\mathcal E$; it is the continuation of $P_{r(\mathcal E)}$.

(c) The proofs of Proposition~\ref{prop:minimum} and Lemma~\ref{lem:tangent-minimum} use the
properties (a), (b), the positivity of the multipliers of the cycle, and one more
inequality: for $0.9\,\mathsf d_0\le w-u\le\mathsf d_0$ the integral of\/
$-\partial_Y\partial_{Y'}\mathsf S$ over the rectangle
$[u,\frac{u+w}2]\times[\frac{u+w}2,w]$ is greater than the maximum of the function\/
$\mathsf v$. For $\theta=0$ this is a strict inequality on a compact set of $(u,w,r)$.
\end{proof}

For $(\mathcal E,\theta)$ as in the lemma let $\mathcal R=\mathcal R_{\mathcal E,\theta}$
be the map of the links, $\mathsf o=(m,p^-(m,m))$ its fixed point, and let $W^u_\rho$,
$W^s_\rho$ be the local unstable and stable curves of\/ $\mathsf o$ in its
$\rho$-neighbourhood, where $\rho>0$ is a small number independent of
$(\mathcal E,\theta)$: the sets of the points whose backward, respectively forward, orbits
stay in this neighbourhood. By Theorem~\ref{thm:maps} they are curves of class $C^3$ which
depend on $(\mathcal E,\theta)$ with three derivatives. For a chain $(u_i)$ we write
$a_i=(u_i,p^-(u_i,u_{i+1}))$, and we number the chains of the minimal cost so that
\begin{equation}\label{eq:chain-centre}
 u_{-1}<m+\tfrac12\le u_0 .
\end{equation}

\begin{lemma}[uniform tails]\label{lem:tails}
There is an integer $i_0$ such that for every family of corrections,
$|\theta|\le\varrho_3$, $\mathcal E\in\mathcal I_P$ and every chain of the minimal cost
numbered by \eqref{eq:chain-centre} we have $a_i\in W^u_\rho$ for $i\le-i_0$ and
$a_i-(1,0)\in W^s_\rho$ for $i\ge i_0$.
\end{lemma}

\begin{proof}
The cost of the chain with $n$ equal steps, $1/n\le\mathsf d_0$, which was used in the proof
of Proposition~\ref{prop:minimum}, is bounded by a constant $C_1$ for all
$(\mathcal E,\theta)$; hence so is the minimal cost. Let $\delta_1>0$ be so small that
$|a-\mathsf o|\le\rho$ for the point $a=(u,p^-(u,w))$ whenever $u$ and $w$ lie in the
$\delta_1$-neighbourhood of $m$, and similarly for $m+1$. On the interval
$[m+\delta_1,m+1-\delta_1]$ the function\/ $\mathsf v$ is at least $c_1>0$, uniformly in
$(\mathcal E,\theta)$. Every term of the cost satisfies\/
$\mathsf c(u_i,u_{i+1})\ge\mathsf v(u_i)$, so at most $C_1/c_1$ points of a chain of the
minimal cost lie in this interval. Since the chain increases, by \eqref{eq:chain-centre} we
get $u_i<m+\delta_1$ for $i\le-2-C_1/c_1$ and $u_i>m+1-\delta_1$ for $i\ge C_1/c_1$. For
$i\le-3-C_1/c_1$ all the points $a_{i'}$, $i'\le i$, lie in the $\rho$-neighbourhood of\/
$\mathsf o$; they form a backward orbit of $a_i$, so $a_i\in W^u_\rho$. The second assertion
is proved in the same way.
\end{proof}

Thus for a chain of the minimal cost and $j\in\{-1,0\}$ the point $a_j$ lies on the two
curves
\[
 \mathsf C^u_j=\mathcal R^{\,i_0+j}\bigl(W^u_\rho\bigr),\qquad
 \mathsf C^s_j=\mathcal R^{-(i_0-j)}\bigl(W^s_\rho+(1,0)\bigr),
\]
where the powers of $\mathcal R$ are taken along the orbit of the chain. Near $a_j$ these
are curves of class $C^3$, depending on $(\mathcal E,\theta)$ with three derivatives, and
they are the traces on $\Sigma_+$ of the unstable and of the stable manifold of the cycle
$\gamma_\theta(\mathcal E)$. The chain is \emph{tangent} if the two curves are tangent at
$a_j$; this does not depend on $j$. If a chain of the minimal cost is not tangent, its orbit
is a homoclinic orbit of $\gamma_\theta(\mathcal E)$ which is transverse in the level.

Let $\mathfrak K$ be the set of the triples $(\mathcal E,a_{-1},a_0)$ for which there are
families of corrections with parameters $\theta_n\to0$, levels
$\mathcal E_n\to\mathcal E$ in $\mathcal I_P$, and tangent chains of the minimal cost for
$(\mathcal E_n,\theta_n)$ whose points $a_{-1}^{(n)}$, $a_0^{(n)}$ tend to $a_{-1}$, $a_0$;
the case $\theta_n=0$ is included. We consider the angles modulo the shift by an integer, so
that $m\in[0,1)$.

\begin{lemma}[limits of tangent minimizers]\label{lem:tangent-limits}
The set $\mathfrak K$ is compact. For every $(\mathcal E,a_{-1},a_0)\in\mathfrak K$:
\begin{enumerate}[label=\textup{(\alph*)},leftmargin=*]
\item $a_0=\mathcal R(a_{-1})$ for the map $\mathcal R=\mathcal R_{\mathcal E,0}$, the
points $a_{-1},a_0$ belong to an orbit of $\mathcal R$ which is homoclinic to the fixed
point\/ $\mathsf o$ and different from it, and $a_j\in\mathsf C^u_j\cap\mathsf C^s_j$ for
$j=-1,0$, where the curves are those of\/ $(\mathcal E,0)$;
\item for $j=-1$ or for $j=0$ the curves\/ $\mathsf C^u_j$, $\mathsf C^s_j$ are graphs
$p=f_u(Y)$, $p=f_s(Y)$ near $a_j$, and the function $f_u-f_s$ vanishes at the abscissa of
$a_j$ together with its first two derivatives;
\item for this $j$, for every sequence as in the definition of $\mathfrak K$ and for all
large $n$, the curves\/ $\mathsf C^u_j$, $\mathsf C^s_j$ of\/ $(\mathcal E_n,\theta_n)$ are
graphs near $a_j^{(n)}$, and the difference of the two functions vanishes at the abscissa of
$a_j^{(n)}$ together with its first two derivatives.
\end{enumerate}
\end{lemma}

\begin{proof}
The triples range in a bounded set, and the set $\mathfrak K$ is closed by the diagonal
argument. Let $(\mathcal E,a_{-1},a_0)\in\mathfrak K$, with an approximating sequence. The
steps of the chains are less than $0.9\,\mathsf d_0$, so the points $a_i^{(n)}$ with
$|i|\le i_0$ are obtained from $a_{-1}^{(n)}$ by powers of the maps $\mathcal R$, which are
defined and continuous on a neighbourhood; hence these points converge, the limits $a_i$
form a segment of an orbit of $\mathcal R_{\mathcal E,0}$, and by
Lemma~\ref{lem:tails} we get $a_{-i_0}\in W^u_\rho$ and $a_{i_0}-(1,0)\in W^s_\rho$. Thus the
orbit is homoclinic to\/ $\mathsf o$. By \eqref{eq:chain-centre} the abscissa $u_0$ of
$a_0$ satisfies $m+\frac12\le u_0\le m+\frac12+0.9\,\mathsf d_0<m+1$, so the orbit is not the
fixed point. The curves\/ $\mathsf C^{u}_j$, $\mathsf C^s_j$ of $(\mathcal E_n,\theta_n)$
converge near $a_j$ with two derivatives to those of $(\mathcal E,0)$, and the tangency
passes to the limit. This proves (a), and the limit curves are tangent at $a_{-1}$ and at
$a_0$.

By Lemma~\ref{lem:links}(b) the image under $\mathcal R$ of a vertical tangent vector is not
vertical. Hence the common tangent of the limit curves is not vertical at $a_{-1}$ or at
$a_0$; let $j$ be the corresponding index. Then the curves are graphs near $a_j$, and so are
the curves of $(\mathcal E_n,\theta_n)$ near $a_j^{(n)}$ for large $n$. By
Lemma~\ref{lem:tangent-minimum}, which holds for these systems by
Lemma~\ref{lem:corr-links}(c), the difference of the two functions vanishes at the abscissa
of $a_j^{(n)}$ together with two derivatives. This is (c), and (b) follows in the limit.
\end{proof}

Note that the limit chain in (b) is not claimed to be of the minimal cost.

For a point of $\mathfrak K$ and the index $j$ of the lemma, the curves\/
$\mathsf C^u_j$, $\mathsf C^s_j$ near $a_j$, for the levels close to $\mathcal E$ and for
small $\theta$, define a chart in the sense of Section~\ref{ss:corr-charts}, after the
return to the original variables: its section is $\Sigma_+$, and its cycles are
$\gamma_1=\gamma_2=\gamma_\theta(\mathcal E)$. We call it a \emph{minimizer chart}. By
(b) it has a triple zero at $\theta=0$, and by (c) the tangent chains of the minimal cost
which are close to the given point of $\mathfrak K$ give triple zeros of this chart.

\subsection{The choice of the correction}\label{ss:corr-choice}

\begin{proposition}[the correction]\label{prop:correction}
For $\eta\in(0,\eta_0]$ and $e_{\mathrm{cut}}$ as in Section~\textup{\ref{ss:corr-setting}}
there are a finite set\/ $\mathsf S_\Psi\subset\Z^2$ and, for every finite set\/
$\mathsf S\supset\mathsf S_\Psi$, a number $\varrho_{\mathsf S}>0$ such that for almost every
$\Psi\in\mathfrak T_{\mathsf S}$ with coefficients less than $\varrho_{\mathsf S}$ in absolute
value the following holds for the Hamiltonian\/ $\mathsf H_0+\Psi$ and for both signs
$\sigma$:
\begin{enumerate}[label=\textup{(\alph*)},leftmargin=*]
\item the loop charts and the turn charts have no triple zeros;
\item for no level $\mathcal E\in\mathcal I_P$ there is a tangent chain of the minimal cost.
\end{enumerate}
Consequently every cycle of the families has a homoclinic orbit which is transverse in the
level, and, if $D<0$, there are levels $\mathcal E'$, $\mathcal E''$ in the interval of the
turn charts such that there are a connection from the cycle of the inner family to the
cycle of the outer family on the level $\mathcal E'$, and a connection in the opposite
direction on the level $\mathcal E''$, both transverse in the level.
\end{proposition}

\begin{proof}
\emph{The assumptions \ref{V1}, \ref{V2}.} Let $(z_*,\mathcal E)$ be a zero of the splitting
function of a loop chart or of a turn chart for $\theta=0$. The orbit\/ $\Gamma$ through
the corresponding point is not periodic: in a turn chart it is asymptotic to two different
cycles, and in a loop chart the window does not contain the point of the cycle. By
Lemma~\ref{lem:charts}(c) the condition \ref{V2} holds with\/ $\mathsf X=\T$: if
$\mathcal E-U_\eta$ vanished identically on a turn of an orbit, then $V(x)$ would differ from
$\mathcal E$ by at most $\eta$ for all $x$, which is impossible because the oscillation of
$V$ is greater than $2\eta_0$. For a point of a minimizer chart which corresponds to a
point of $\mathfrak K$ the orbit is not periodic by
Lemma~\ref{lem:tangent-limits}(a). Here we take for\/ $\mathsf X$ the interval
$[\frac14,\frac34]$ of the variable $X$ of Section~\ref{sec:longpass}. The orbit and the
cycle cross the strip over this interval on their outer passages only, with $\dot X>0$; the
orbit does so infinitely many times in the past; and on the strip
$\mathcal E-U_\eta\ge-V-C(r_0^2+\eta)>0$ if $r_0$ and $\eta_0$ are small.

\emph{The finite list.} Let $\mathfrak Z$ be the set of the triple zeros of the loop charts
and of the turn charts at $\theta=0$, for both signs; it is a compact subset of the union
of the sets\/ $\mathsf I\times\mathcal I'$. By Lemma~\ref{lem:rank}, for every point of
$\mathfrak Z$ there are three smooth functions with \eqref{eq:rank}, and by the continuity of
the functional \eqref{eq:functional} the determinant with the same functions does not
vanish on a closed neighbourhood of the point in the chart.

Now let $\varkappa=(\mathcal E,a_{-1},a_0)$ be a point of $\mathfrak K$, with its minimizer
chart and the index $j$. In the same way there are three functions and a closed
neighbourhood\/ $\mathsf N_\varkappa$, in this chart, of the point which corresponds to
$a_j$, on which the determinant does not vanish. We claim that there are an open set
$\mathcal U_\varkappa$ of triples which contains $\varkappa$ and a number
$\varrho_\varkappa>0$ such that for every family of corrections with\/
$|\theta|<\varrho_\varkappa$ every tangent chain of the minimal cost whose triple lies in
$\mathcal U_\varkappa$ gives a triple zero of the minimizer chart of $\varkappa$ in the
interior of\/ $\mathsf N_\varkappa$. Indeed, otherwise there would be tangent chains of the
minimal cost with\/ $|\theta_n|\to0$ whose triples tend to $\varkappa$ and for which this
fails; but by Lemma~\ref{lem:tangent-limits}(c) for large $n$ the curves\/
$\mathsf C^u_j$, $\mathsf C^s_j$ of this sequence, which are the two graphs of the chart,
have a triple zero at the abscissa of $a_j^{(n)}$, and this abscissa and the level tend to
those of the point $\varkappa$.

We choose a finite subcover of $\mathfrak Z$ by the interiors of the closed neighbourhoods
and a finite subcover of $\mathfrak K$ by the sets $\mathcal U_\varkappa$, and replace the
finitely many functions by trigonometric polynomials which are so close to them in $C^8$
that the determinants do not vanish on the closed neighbourhoods. Let\/ $\mathsf S_\Psi$ be
the union of the spectra of these polynomials.

\emph{The count of dimensions.} Let\/ $\mathsf S\supset\mathsf S_\Psi$ be finite, and consider
the family of corrections defined by $\mathfrak T_{\mathsf S}$, with $\theta\in\R^m$. By
the construction, on each of the closed neighbourhoods the matrix of the derivatives of the
three functions $d,\partial_zd,\partial_z^2d$ of the corresponding chart with respect to
$\theta$ has the rank three at $\theta=0$. These derivatives are continuous, so the rank is
three for $|\theta|\le\varrho$ with some $\varrho\in(0,\varrho_3]$; recall that the charts,
the links and the chains of the minimal cost are considered only for $|\theta|\le\varrho_3$,
and that $|\theta|$ is a norm for this family. Hence in the product of the open
neighbourhood and of the ball $\{|\theta|<\varrho\}$, a set of dimension $m+2$ with the
coordinates $(z,\mathcal E,\theta)$, the triple zeros form a submanifold of class $C^1$ and
of dimension $m-1$. Its projection to the space of $\theta$ has measure zero. Let\/
$\mathfrak N$ be the union of these projections over the finite list; it has measure zero.

Decreasing $\varrho$ we achieve that for $|\theta|<\varrho$ every triple zero of a loop
chart or of a turn chart lies in one of the neighbourhoods which cover $\mathfrak Z$:
otherwise there would be triple zeros with $\theta_n\to0$ outside the union of the open
neighbourhoods, and a limit point of them would be a point of $\mathfrak Z$ outside this
union. Similarly, we take $\varrho$ less than the numbers $\varrho_\varkappa$ of the finite
subcover and so small that for\/ $|\theta|<\varrho$ the triple of every tangent chain of the
minimal cost on a level of $\mathcal I_P$ lies in one of the sets $\mathcal U_\varkappa$ of
the subcover: otherwise a sequence of such triples with\/ $|\theta_n|\to0$ outside the
union of these sets would have a limit, which belongs to $\mathfrak K$ by its definition.
By the choice of\/ $\mathcal U_\varkappa$ and $\varrho_\varkappa$ such a chain gives a
triple zero of the corresponding minimizer chart in\/ $\mathsf N_\varkappa$. Therefore for
$|\theta|<\varrho$, $\theta\notin\mathfrak N$ the assertions (a) and (b) hold. We take for
$\varrho_{\mathsf S}$ the number $\varrho$ divided by the constants of the normalization of
the basis.

\emph{The consequences.} Let (a) and (b) hold. By Lemma~\ref{lem:charts}(a) every cycle
$\gamma^\sigma(e)$, $e\ge e_\flat$, has a simple zero in a window, hence a transverse
homoclinic orbit. For a level $\mathcal E\in\mathcal I_P$ there is a chain of the minimal
cost by Lemma~\ref{lem:corr-links}(c), it is not tangent, and its orbit is a transverse
homoclinic orbit. By Lemma~\ref{lem:junction} these two cases cover all the cycles of the
families. In a turn chart the equation $d=0$ defines a function
$\mathcal E=\mathsf L(z)$ on the window with values in the interior of\/ $\mathcal I'$, by
Lemma~\ref{lem:charts}(b). At a point where $\mathsf L'=0$ we have $\partial_zd=0$, hence
$\partial_z^2d\ne0$ and\/ $\mathsf L''\ne0$. Thus\/ $\mathsf L'$ does not vanish identically,
and a point $z$ with\/ $\mathsf L'(z)\ne0$ is a simple zero of $d$ on the level
$\mathsf L(z)$.
\end{proof}

\begin{remark}\label{rem:correction}
\begin{enumerate}[label=\textup{(\arabic*)},leftmargin=*]
\item The correction is chosen after the strength and the cut, and its admissible size
$\varrho_{\mathsf S}$ depends on them. In particular it may be necessary to take it
exponentially small with respect to the twist \eqref{eq:twist-lower} of the map of the
links; this causes no difficulty, since no lower bound for the correction is needed.
\item The level of the homoclinic orbit of a cycle is the level of the cycle, while the two
connections at the turn are obtained on two levels which are not prescribed and are, in
general, different.
\item For a correction as in the proposition the transversal intersections are stable. By
the compactness of the intervals of the levels, the interval of the levels of each family
has a finite cover by closed intervals such that on each of them a transverse homoclinic
point depends smoothly on the level, with a lower bound for the angle between the two
manifolds. The form in which this stability is used for the original system is given in
Part~VI.
\end{enumerate}
\end{remark}

\subsection{Coverings and the ends of the families}\label{ss:active-lift}
Let $\Lambda\subset\Z^2$ be a lattice of index $N$ whose two coordinate projections are $\Z$,
as in Section~\ref{ss:active-model}, and let $c_0\ne0$. We consider the Hamiltonian
$c_0\,\mathsf H$ on $(\R^2/\Lambda)\times\R^2$, where\/ $\mathsf H=\mathsf H_0+\Psi$ with a
correction as in Proposition~\ref{prop:correction}. In the applications $c_0$ is the common
factor of the model in the normal form of a node, and its sign is not at our disposal.

\begin{proposition}[the lift]\label{prop:lift}
\begin{enumerate}[label=\textup{(\alph*)},leftmargin=*]
\item The preimage in $(\R^2/\Lambda)\times\R^2$ of each cycle of the families, and of the
cycle $C_s^\sigma$, is one simple cycle of the Hamiltonian $c_0\,\mathsf H$. If\/
$\mathcal T$ is the period of the original cycle, the period of the lifted one is
$\widehat{\mathcal T}=N\,\mathcal T/|c_0|$. It is hyperbolic in its level with positive
multipliers. The preimages of the homoclinic orbits and of the connections are homoclinic
orbits and connections of the lifted cycles, transverse in the level; if $c_0<0$, the
directions of the connections are reversed.
\item Let $\mathcal A(\mathcal E)$ be the integral of $I\,dx+J\,dz$ over the lifted cycle of a
family, oriented by the flow of $c_0\,\mathsf H$. Then
\[
 \frac{d\mathcal A}{d(c_0\mathcal E)}=\widehat{\mathcal T},\qquad
 \frac{d}{d\mathcal A}\,\frac1{\widehat{\mathcal T}}
 =-\frac{c_0}{N^2}\,\frac{\mathcal T'(\mathcal E)}{\mathcal T(\mathcal E)^3}\ne0 .
\]
\end{enumerate}
\end{proposition}

\begin{proof}
(a) The class of the vector $(1,0)$ generates the group $\Z^2/\Lambda$, which has $N$
elements: for every integer vector there is a vector of $\Lambda$ with the same second
coordinate, and the difference is a multiple of $(1,0)$. The same is true for $(0,1)$.
Hence a closed curve on $\T^2$ whose homology class is $\pm(1,0)$ or $\pm(0,1)$ has a
connected preimage in $\R^2/\Lambda$, which covers it $N$ times. The windings of the cycles
are of this form. The multiplication of the Hamiltonian by $c_0$ multiplies the velocities
by $c_0$. Since the preimage of a cycle is connected, it is one cycle, which closes for the
first time after $N$ turns of the original one; so its minimal period is
$N\mathcal T/|c_0|$, and it is simple. The return map of the lifted cycle is the $N$-th power
of the return map of the original one if $c_0>0$, and of its inverse if $c_0<0$, so its
multipliers are the $N$-th powers of the original ones or of their inverses; in particular
they are positive. The remaining assertions are local.

(b) For a family of cycles of an autonomous Hamiltonian the derivative of the action with
respect to the level is the period; this follows from the equations of Hamilton, the
boundary terms cancelling by the periodicity. For the lifted cycle, oriented by the flow of
$c_0\mathsf H$, the action is $N\sign(c_0)$ times the action of the original cycle. Hence
$d\mathcal A/d\mathcal E=N\sign(c_0)\,\mathcal T$, which gives the first formula, and
\[
 \frac{d}{d\mathcal A}\,\frac{|c_0|}{N\mathcal T}
 =-\frac{|c_0|\,\mathcal T'}{N\mathcal T^2}\cdot\frac1{N\sign(c_0)\,\mathcal T} .
\]
It does not vanish by the twist of the family.
\end{proof}

Thus the sign of the twist of a lifted family is determined by $c_0$ and does not depend on
the index.

On the covering the angles $x$ and $z$ are not coordinates. Since the first projection of
$\Lambda$ is $\Z$, there is an integer $j$ with $(1,j)\in\Lambda$, and then $\Lambda$ is
generated by $(1,j)$ and $(0,N)$. Hence
\[
 x\quad\text{and}\quad w=\frac{z-jx}{N}
\]
are angles on $\R^2/\Lambda$, which form a system of coordinates. In the same way
$\Lambda$ is generated by $(j',1)$ and $(N,0)$ for some integer $j'$, and
$w'=(x-j'z)/N$ and $z$ are angles which form a system of coordinates. We may assume that
$0\le j,j'<N$. The next proposition describes the two ends of the families in these
coordinates; it will be used in Part~VI to join the model with the edge charts of
Section~\ref{sec:edges}.

\begin{proposition}[the ends on the covering]\label{prop:ends}
There is a constant $c_2>0$, depending only on $A,b,D,V$, such that the following holds for
the lifted cycles, for a correction\/ $\Psi$ as in Proposition~\textup{\ref{prop:correction}}
with sufficiently small coefficients; the smallness which is required depends on $\eta$ and
$e_{\mathrm{cut}}$ only, and not on the lattice.
\begin{enumerate}[label=\textup{(\alph*)},leftmargin=*]
\item \emph{The old saddle.} On the part of the covering where $|x|<\frac12$ let
\[
 Y=\frac{z-bx}{N},\qquad p_Y=N\,J;\qquad\text{then}\quad
 I\,dx+J\,dz=(I+bJ)\,dx+p_Y\,dY ,
\]
$Y$ is an angle, and the kinetic part of\/ $\mathsf H$ is
$\frac A2(I+bJ)^2+\frac{D}{2N^2}\,p_Y^2$. The lifted cycle $C_s^\sigma$ is the graph of an
analytic map from the circle of the angle $Y$ to the variables $(x,I+bJ,p_Y)$, on which
\[
 |x|+|I+bJ|\le c_1\,r_c^2,\qquad
 \Bigl|p_Y+\frac{\sigma b}{D}\,N r_c\Bigr|\le\tfrac1{10}\,\frac{|b|}{|D|}\,N r_c ,
\]
and the angle $Y$ changes by $-\sigma\sign(b)\sign(c_0)$ in a period. If $N\,r_c\le c_2$,
the cycle is also a graph over the circle of the angle $w$.
\item \emph{The far end.} On the part of the covering where $|z|<\frac12$ let
\[
 \alpha=\frac{Ab}{C},\qquad Y=\frac{x-\alpha z}{N},\qquad p_Y=N\,I;\qquad\text{then}\quad
 I\,dx+J\,dz=p_Y\,dY+(J+\alpha I)\,dz ,
\]
$Y$ is an angle, and the kinetic part of\/ $\mathsf H$ is
$\frac C2(J+\alpha I)^2+\frac{AD}{2CN^2}\,p_Y^2$, where $AD/C>0$. The lifted cycle of the
level $\mathcal E_{\mathrm{cut}}$ is the graph of an analytic map from the circle of the angle
$Y$ to the variables $(z,J+\alpha I,p_Y)$, on which the estimates \eqref{eq:active-far-end} hold,
and $Y$ changes by $\sigma\sign(c_0)$ in a period. If $e_{\mathrm{cut}}\ge N/c_2$, the cycle
is also a graph over the circle of the angle $w'$.
\end{enumerate}
\end{proposition}

\begin{proof}
(a) The identity for the forms is verified directly, and $J=p_Y/N$ gives the kinetic part.
When $z$ increases by $N$ for a fixed $x$, we return to the same point of the covering, so
$Y$ is an angle. On $C_s^\sigma$ the estimates \eqref{eq:active-saddle-end} hold; for\/
$\Psi=0$ this is Proposition~\ref{prop:long-summary}, with a margin which admits a small
correction, and the smallness of the correction which this requires depends only on $\eta$.
We use only these estimates and the equations of motion of\/ $\mathsf H$, which give
$\dot x=A(I+bJ)$ and $\dot Y=(\dot z-b\dot x)/N=DJ/N$ for any correction. By
\eqref{eq:active-saddle-end}, $|DJ|\ge\frac9{10}|b|\,r_c$, and $DJ$ has the sign of
$-\sigma\sign b$. Hence $Y$ is strictly monotone on the cycle, which is therefore the graph of
an analytic map from the circle of\/ $Y$; since $x$ has no winding along $C_s^\sigma$, while
$z$ changes by $-\sigma\sign b$ in each turn of the original cycle, $Y$ changes by
$-\sigma\sign(b)\sign(c_0)$ in a period of the lifted cycle, which is oriented by the flow of
$c_0\mathsf H$. Moreover
\[
 \Bigl|\frac{dx}{dY}\Bigr|=\frac{NA\,|I+bJ|}{|DJ|}\le\frac{10}9\,\frac{NA\,c_1r_c}{|b|} .
\]
Finally $w=Y+(b-j)\,x/N$ with $0\le j<N$, so that $|b-j|<N$ and
$|dw/dY-1|\le\frac{10}9NAc_1r_c/|b|$. We put
$c_2=\min\bigl\{9|b|/(20Ac_1),\,1/(4c_1')\bigr\}$, where $c_1'$ is the constant $c_1$ of
Proposition~\ref{prop:rotations}(d), which is used in (b); $c_2$ depends only on $A,b,D,V$. If\/
$N\,r_c\le c_2$, then $|dw/dY-1|\le\frac12$, so $w$ is strictly monotone on the cycle and
changes by the same amount as $Y$ in a period; thus the cycle is a graph over the circle of
$w$.

(b) Again the identity is verified directly, and
\[
 \tfrac A2(I+bJ)^2+\tfrac D2J^2=\tfrac C2\,(J+\alpha I)^2+\frac{AD}{2C}\,I^2 .
\]
When $x$ increases by $N$ for a fixed $z$, we return to the same point, so $Y$ is an angle.
By Proposition~\ref{prop:rotations}(d), with a margin for the correction, on the cycle of
the level $\mathcal E_{\mathrm{cut}}$ the angle $z$ is a function of $x$ with\/
$|\partial_xz|\le2c_1/e_{\mathrm{cut}}$, where $c_1$ is the constant of that proposition.
Hence $Y$ and $w'=Y+(\alpha-j')\,z/N$ are strictly monotone functions of $x$ on the cycle,
on which $x$ is an analytic parameter: the first one because
$2|\alpha|\,c_1<e_1\le e_{\mathrm{cut}}$ by the choice of $e_1$, the second one under the
condition $2Nc_1/e_{\mathrm{cut}}<1$, which holds if $e_{\mathrm{cut}}\ge N/c_2$, because
$c_2\le1/(4c_1)$ by the definition of $c_2$ in (a). The angle $Y$ changes by $\sigma$ when $x$
changes by $\sigma N$. The
smallness of the correction which is needed for these assertions is that of the margins in
the estimates of Proposition~\ref{prop:rotations}(d) and in \eqref{eq:active-saddle-end};
it does not depend on $N$.
\end{proof}

In (a) the coefficient $D/N^2$ of the square of the momentum $p_Y$ and in (b) the
coefficient $AD/(CN^2)$ are the coefficients of the weak pair in the edge charts at the two
ends; compare Section~\ref{sec:edges}.

\subsection{Proof of Theorem~\ref{thm:active}}\label{ss:active-proof}
Let $\eta_0$ be as in Section~\ref{ss:corr-setting}, $\eta\in(0,\eta_0]$, let
$e_0=e_1$ be the number of Proposition~\ref{prop:rotations}(d), and let
$e_{\mathrm{cut}}\ge e_0$. Let\/
$\mathsf S_\Psi$ be the set of Proposition~\ref{prop:correction}, and let $\varrho_\Psi$ be
less than the number $\varrho_{\mathsf S_\Psi}$ of that proposition and so small that the
coefficients of the corresponding family of corrections satisfy
$|\theta|\le\varrho_3$. For almost every\/ $\Psi\in\mathfrak T_{\mathsf S_\Psi}$ with
coefficients less than $\varrho_\Psi$ the conclusions of
Proposition~\ref{prop:correction} hold. For such\/ $\Psi$ we take the continued families of
Lemma~\ref{lem:corr-cycles}; the cycle of the level $\mathcal E$ is denoted by
$\gamma^\sigma(\mathcal E)$ in the case $D>0$, and by $\gamma^\sigma_{\mathrm{in}}(\mathcal E)$,
$\gamma^\sigma_{\mathrm{out}}(\mathcal E)$ for the inner and the outer family in the case
$D<0$.

(i) The properties of the cycles and the twist are given by
Lemma~\ref{lem:corr-cycles}(a), and the transverse homoclinic orbits by
Proposition~\ref{prop:correction}. The inequalities $\mathcal E_t<\mathcal E_P<0$ in the
case $D<0$ were noted in Section~\ref{ss:corr-setting}.

(ii) The two connections are given by Proposition~\ref{prop:correction}; their levels lie
in the interval of the turn charts, which is contained in
$(\mathcal E_t,\mathcal E_P)$.

(iii) The cycle $P^\sigma$ is $\gamma_\theta(\mathcal E_P)$, the continuation of
$P_{r_c}$. The cycle $C_s^\sigma$ and the two connections are given by
Lemma~\ref{lem:corr-cycles}(b). For\/ $\Psi=0$, by Lemma~\ref{lem:cycle-C} and
Proposition~\ref{prop:long-summary}, on $C_s^\sigma$ we have
$|x|+|I+bJ|\le Cr_c^2\delta$ and\/ $|J+\sigma br_c/D|\le Cr_c(r_c+\delta)$, where
$\delta=\exp(-0.93\lambda_s/r_c)$. For small $\eta_0$ these quantities are less than the
right-hand sides of \eqref{eq:active-saddle-end} with $c_1=1$, and the strict inequalities
persist for small $\varrho_\Psi$. The analytic family of hyperbolic cycles with positive
multipliers to which $C_s^\sigma$ belongs, and its twist, are given by
Lemma~\ref{lem:corr-cycles}(b): it is the continuation of the family of
Lemma~\ref{lem:cycle-C} with the levels in $\mathcal I_C$; it is analytic in the level because
the correction is analytic.

(iv) For\/ $\Psi=0$ the cycle of the level $\mathcal E_{\mathrm{cut}}$ is
$\gamma^\sigma(e_{\mathrm{cut}})$, and Proposition~\ref{prop:far}(c) gives the estimates
\eqref{eq:active-far-end} with a constant $c_1$ depending on the model, because
$|z_c|\le c_1/e$ for\/ $\Psi=0$, the strength is bounded, and
$\sqrt e\cdot(1+\eta)/e\le2/\sqrt e$. Doubling the constant we get strict inequalities,
which persist for small $\varrho_\Psi$.

Finally, if\/ $\mathsf S_\Psi$ is replaced by a larger finite set $\mathsf S$, the same
argument applies with the number $\varrho_{\mathsf S}$ of
Proposition~\ref{prop:correction}. \qed

\section{The model of a node on an old wall}\label{sec:wall}

For $n\ge4$ the model of a node on an old wall has $n-1$ pairs of conjugate variables: the
senior pair and $l=n-2\ge2$ junior pairs. Its analysis follows that of the model of two active
angles, with two new features. First, the return maps act in dimension $2l>2$, so the
invariant manifolds of the cycles are Lagrangian discs of dimension $l$, and the identity
of Section~\ref{ss:exact} has to be replaced by its analogue for a suitable function of one
variable. Secondly, the model must be treated uniformly with respect to the data which are
not known when its tolerances are fixed: the profile $V$ of the senior pair and the ratio
of the scales of the kinetic part. In this section we state the result and study the
unperturbed rotations and the return map. The tools for several dimensions are in
Section~\ref{sec:wall-exact}, the rotations which are far from the old saddle and from the
turning point in Section~\ref{sec:wall-regular}, the turning point in
Section~\ref{sec:wall-minimum}, the rotations near the old saddle in
Section~\ref{sec:wall-long}, and the choice of the correction in
Section~\ref{sec:wall-correction}.

\subsection{The model}\label{ss:wall-model}
Let $l\ge2$. The angles are $x\in\T$ and $z=(z_1,\dots,z_l)\in\T^l$, the momenta are
$I\in\R$ and $J\in\R^l$, and
\begin{equation}\label{eq:wall-H}
 \mathsf H=\tfrac A2\,(I+b\cdot J)^2+\tfrac12\,J\cdot DJ+V(x)+\eta\,Z(z)+\Psi(x,z),\qquad
 D=d\,G,
\end{equation}
\[
 Z(z)=\sum_{i=1}^lw_i\cos(2\pi z_i),\qquad w_1=\kappa^2,\quad w_i=1\ \ (i\ge2).
\]
Here $b\in\R^l$, $G$ is a symmetric matrix of order $l$, and the dot denotes the standard
inner product; the norms of vectors are Euclidean, and the norm of a matrix is its operator
norm with respect to the Euclidean norm. We write $b=(b_1,b_\perp)$ and use the same notation
for the other vectors;
for a matrix the blocks are $G_{11}$, $G_{1\perp}$, $G_{\perp\perp}$. Let
$s=(s_1,\dots,s_l)$ be a vector of signs, $s_i=\pm1$, such that
\[
 s_1=1\quad\text{unless all the signs are }-1 ,
\]
and let numbers $0<b_-<b_+<\frac18$, $\kappa\in(0,1]$ and $\tau_w>0$ be given. The
hypotheses are:
\begin{enumerate}[label=\textup{(B\arabic*)},leftmargin=*]
\item\label{B1} $A>0$, $d>0$, and
\[
 b_-<b_1<b_+,\qquad|b_\perp|+\|G-\diag(s)\|+\frac Ad<\tau_w ;
\]
\item\label{B2} $V$ is a real-analytic function on $\T$ with $V(0)=0$, $V(x)<0$ for
$x\ne0$ and $V''(0)<0$;
\item\label{B3} $\eta>0$, and\/ $\Psi$ is a real trigonometric polynomial on $\T^{l+1}$.
\end{enumerate}
Thus the kinetic part of the junior pairs is close, up to the factor $d$, to the diagonal
form with the signs $s_i$; the vector $b$, which couples the senior pair with the junior
ones, is almost directed along the first axis; and the kinetic part of the senior pair is
small with respect to $d$. The first junior pair is distinguished also by its weight
$\kappa^2$ in the potential. The numbers $b_\pm$, $\kappa$ and $\tau_w$ are the
\emph{tolerances} of the model. In the applications the tolerances are fixed before the
lattice of the node, and hence before the data $A$, $d$, $G$, $b$, $V$, are known;
therefore it is essential which constants depend on the tolerances only. Such constants are
called \emph{absolute}; they may depend also on $l$ and on the signs.

The equations of motion are
\[
 \dot x=A\,(I+b\cdot J),\qquad\dot z=\dot x\,b+DJ,\qquad\dot I=-V'(x)-\partial_x\Psi,\qquad
 \dot J=-\eta\,\nabla Z(z)-\partial_z\Psi .
\]
We use the terms of Section~\ref{ss:active-model}: cycles, their windings, which are now
vectors of\/ $\Z\times\Z^l$, connections and homoclinic orbits, the twist of a family. A
cycle is \emph{hyperbolic in its level} if the return map of a section of the flow in the
level has no multipliers on the unit circle; then its stable and unstable manifolds in the
level have the dimension $l+1$, and two such manifolds are \emph{transverse in the level}
along a common orbit if their tangent spaces span the tangent space of the level.

The number
\[
 \mathsf k=b\cdot D^{-1}b
\]
plays the role of the number $b^2/D$ of the model of two active angles.

\begin{lemma}\label{lem:wall-k}
If\/ $\tau_w\le\frac1{10}\,b_-^2$, then $G$ is invertible,
$\|G^{-1}-\diag(s)\|\le2\tau_w$,
\[
 \sign\mathsf k=s_1,\qquad\tfrac12\,b_-^2\le d\,|\mathsf k|\le2\,b_+^2,\qquad
 1+A\,\mathsf k>\tfrac12 ,
\]
and the first component of the vector $G^{-1}b$ has the sign $s_1$ and the absolute value at
least $\frac12b_-$.
\end{lemma}

\begin{proof}
Since $\diag(s)$ is an orthogonal involution, $G=\diag(s)\,(1+\diag(s)(G-\diag(s)))$ is
invertible, and the series for the inverse gives the bound. Hence
$d\,\mathsf k=b\cdot G^{-1}b=s_1b_1^2+\sum_{i\ge2}s_ib_i^2+O(\tau_w|b|^2)$, where
$|b_\perp|<\tau_w$ and\/ $|b|<\frac18+\tau_w$; this differs from $s_1b_1^2$ by less than
$\frac12b_-^2$. Further $A|\mathsf k|\le2b_+^2\,A/d<\frac12$. The first component of
$G^{-1}b$ differs from $s_1b_1$ by at most $2\tau_w|b|$.
\end{proof}

\subsection{The statement}\label{ss:wall-statement}
For a vector of signs $s$ let $z_s\in\T^l$ be the point with the coordinates $z_{s,i}=0$
if $s_i=1$ and $z_{s,i}=\frac12$ if $s_i=-1$, so that $\cos(2\pi z_{s,i})=s_i$, and let
$z_*\in\T^{l-1}$ be the point formed by its last $l-1$ coordinates. In the next theorem $p=\sqrt{d/\eta}\,J$ denotes the momenta of the
junior pairs in the units in which the Hamiltonian of these pairs is
$\eta\,(\frac12\,p\cdot Gp+Z(z))$.

\begin{theorem}[a node on an old wall]\label{thm:wall}
Let $l\ge2$, a vector of signs $s$, numbers $0<b_-<b_+<\frac18$ and $\kappa\in(0,1]$ be
given. There are numbers $\tau_w>0$ and $\epsilon_w\in(0,b_-^2)$, depending only on these
data, with the following property. Let $A,d,G,b,V$ satisfy \ref{B1}, \ref{B2}. There
is $\eta_0>0$ such that for every $\eta\in(0,\eta_0]$ there is $e_0>0$, and for every
$e_{\mathrm{cut}}\ge e_0$ there are a finite set\/ $\mathsf S_\Psi\subset\Z^{l+1}$ and a
number $\varrho_\Psi>0$ such that for almost every real trigonometric polynomial\/ $\Psi$
with the spectrum in\/ $\mathsf S_\Psi$ and with coefficients less than $\varrho_\Psi$ in
absolute value, and for each of the two signs $\sigma=\pm1$, the system \eqref{eq:wall-H}
has the following orbits, with levels $\mathcal E_P$, $\mathcal E_t$ and
$\mathcal E_{\mathrm{cut}}$ which are specified after the statement.
\begin{enumerate}[label=\textup{(\roman*)},leftmargin=*]
\item \emph{Rotations.} If $s_1=1$, there is an analytic family of cycles
$\gamma^\sigma(\mathcal E)$, $\mathcal E_P\le\mathcal E\le\mathcal E_{\mathrm{cut}}$. If all
the signs are $-1$, there are two analytic families:
$\gamma^\sigma_{\mathrm{in}}(\mathcal E)$, $\mathcal E_t\le\mathcal E\le\mathcal E_P$, and
$\gamma^\sigma_{\mathrm{out}}(\mathcal E)$,
$\mathcal E_t\le\mathcal E\le\mathcal E_{\mathrm{cut}}$, where
$\mathcal E_t<\mathcal E_P<0$. Each of these cycles lies in the level $\mathcal E$, is
simple, has the winding $(\sigma,0)$ and is hyperbolic in its level, none of its multipliers
is a negative real number, and it has a homoclinic orbit which is transverse in the level.
Each family has a twist.
\item \emph{The turn.} If all the signs are $-1$, there are levels
$\mathcal E',\mathcal E''\in(\mathcal E_t,\mathcal E_P)$ such that there are a connection
from $\gamma^\sigma_{\mathrm{in}}(\mathcal E')$ to
$\gamma^\sigma_{\mathrm{out}}(\mathcal E')$ and a connection from
$\gamma^\sigma_{\mathrm{out}}(\mathcal E'')$ to $\gamma^\sigma_{\mathrm{in}}(\mathcal E'')$,
both transverse in the level.
\item \emph{The old saddle.} Let $P^\sigma$ be the cycle of the level $\mathcal E_P$ in the
family $\gamma^\sigma$, respectively $\gamma^\sigma_{\mathrm{in}}$. In the same level there
is a simple cycle $C_s^\sigma$ with the winding $(0,-\sigma\mathbf e_1)$, where
$\mathbf e_1=(1,0,\dots,0)$, hyperbolic in its level, without multipliers which are negative
real numbers, and belonging to an analytic family of such cycles with a twist, and there are a
connection from $P^\sigma$ to $C_s^\sigma$ and a
connection from $C_s^\sigma$ to $P^\sigma$, both transverse in the level. The cycle
$C_s^\sigma$ is a graph over the angle $z_1$, on which
\begin{equation}\label{eq:wall-saddle-end}
 |x|+|I+b\cdot J|\le c_1\,\eta,\qquad
 \Bigl|p_1+\frac{\sigma s_1b_1}{\sqrt{\epsilon_w}}\Bigr|\le\tfrac1{32},\qquad
 |p_\perp|+|z_\perp-z_*|\le\tfrac1{32},
\end{equation}
where $x$ is taken in $(-\frac12,\frac12)$, together with the derivatives of the first
order with respect to $z_1$ of the functions under the signs of the absolute value.
\item \emph{The far end.} The cycle of the level $\mathcal E_{\mathrm{cut}}$ is a graph over
the angle $x$, on which, together with the derivatives of the first order with respect to
$x$,
\begin{equation}\label{eq:wall-far-end}
 |z-z_s|\le\frac{c_1}{e_{\mathrm{cut}}},\qquad
 \Bigl|I-\sigma\sqrt{\tfrac{2e_{\mathrm{cut}}}A}\,(1+A\mathsf k)\Bigr|
 +\bigl|J+I\,\beta\bigr|\le\frac{c_1}{\sqrt{e_{\mathrm{cut}}}},\qquad
 \beta=A\,(D+A\,b\otimes b)^{-1}b .
\end{equation}
\end{enumerate}
The constant $c_1$ depends on $A,d,G,b,V$. The assertions remain true if the set\/
$\mathsf S_\Psi$ is replaced by a larger finite set and $\varrho_\Psi$ is decreased
accordingly.
\end{theorem}

The remarks which follow Theorem~\ref{thm:active} apply here as well: the order of the
choices is the model, the strength, the cut, the correction; and the connections lie in
single levels. The conclusions are stable under small changes of the potential, because they
are expressed by open conditions: a cycle which is hyperbolic in its level continues together
with its multipliers, and transversal intersections persist; see Lemma~\ref{lem:wc-cycles}
and the beginning of Section~\ref{ss:nodes-descent}. Unlike Theorem~\ref{thm:active}, the
theorem does not claim that the multipliers are positive: the linearizations of the limit
fields of Section~\ref{ss:wall-field} at their equilibria can have non-real eigenvalues, and
then the cycles have non-real multipliers. What is used later, in
Proposition~\ref{prop:ring-family}, is that no multiplier is a negative real number. As in Section~\ref{ss:corr-setting}, a real
trigonometric polynomial is said to have the spectrum in a finite set\/ $\mathsf S$ if its
spectrum is contained in $\mathsf S\cup(-\mathsf S)$.

As after Theorem~\ref{thm:active}, the levels are described in the course of the proof:
$\mathcal E_{\mathrm{cut}}=\mathcal E_0(e_{\mathrm{cut}})$ is the level \eqref{eq:wall-branch}
of the unperturbed rotation with the label $e_{\mathrm{cut}}$; $\mathcal E_P$ is the level of
the long rotation with the parameter $r=\sqrt{d\eta/\epsilon_w}$ of
Section~\ref{sec:wall-long}, which tends to zero with $\eta$ and depends on $\sigma$; and
$\mathcal E_t$ exceeds the minimal level $\mathcal E_*$ of the unperturbed rotations by a
quantity of order $\eta^{2/3}$. In addition, the numbers
$\tau_w$ and $\epsilon_w$ are chosen before the data. The number $\epsilon_w$ determines the
level of the cycles $P^\sigma$ and $C_s^\sigma$: in the units of the theorem the momentum
$p_1$ on $C_s^\sigma$ is close to $-\sigma s_1b_1/\sqrt{\epsilon_w}$, which is greater than
one in absolute value because $\epsilon_w<b_-^2$, and for the two directions $\sigma$ the two
cycles lie on the opposite sides of the resonance $p_1=0$ of the first junior pair. This is the form in which the ends
of the families are joined with the strip along the old wall in Part~VI. The point $z_s$ in
\textup{(iv)} is the selected equilibrium of the junior pairs in the limit of the far end;
see Section~\ref{sec:wall-regular}.

\subsection{The unperturbed rotations}\label{ss:wall-branch}
Let $T(e)$ and $\Theta(e)=-T'(e)/T(e)^3$ be the functions of Section~\ref{ss:active-branches};
Lemma~\ref{lem:pendulum} holds for them. For $\eta=0$, $\Psi=0$ the momentum $J$ is
constant, the pair $(x,I+b\cdot J)$ is a pendulum with the energy
$e=\mathcal E-\frac12J\cdot DJ$, and during one turn of $x$ in the direction $\sigma$ the
angles $z$ increase by the vector
\begin{equation}\label{eq:wall-varpi}
 \varpi(\mathcal E,J)=\sigma\,b+T\bigl(\mathcal E-\tfrac12J\cdot DJ\bigr)\,DJ .
\end{equation}
The \emph{branch} of the rotations with the winding $(\sigma,0)$ is
\begin{equation}\label{eq:wall-branch}
 J=J_0(e)=-\frac{\sigma}{T(e)}\,D^{-1}b,\qquad
 \mathcal E=\mathcal E_0(e)=e+\frac{\mathsf k}{2\,T(e)^2},\qquad e>0 .
\end{equation}

\begin{lemma}[the branch]\label{lem:wall-branch}
Let\/ $\tau_w\le\frac1{10}b_-^2$.
\begin{enumerate}[label=\textup{(\alph*)},leftmargin=*]
\item $\mathcal E_0'=1+\mathsf k\,\Theta$. The matrix $\partial_J\varpi$ is symmetric at
every point, and at the points \eqref{eq:wall-branch}
\[
 \partial_J\varpi=T\,(D+\Theta\,b\otimes b),\qquad
 \det\partial_J\varpi=T^l\det D\cdot\mathcal E_0',\qquad
 \partial_{\mathcal E}\varpi=-\frac{\sigma T'}{T}\,b .
\]
\item If $s_1=1$, then $\mathcal E_0'>1$, and $\mathcal E_0$ maps $(0,\infty)$ onto itself.
\item If all the signs are $-1$, there is a unique point $e_*>0$ with
$\mathcal E_0'(e_*)=0$; moreover $\mathcal E_0''(e_*)>0$, the function $\mathcal E_0$
decreases on $(0,e_*]$ from $0$ to $\mathcal E_*=\mathcal E_0(e_*)<0$ and increases on
$[e_*,\infty)$ to $+\infty$, and $\mathcal E_0'\to1+A\mathsf k>\frac12$ as $e\to\infty$. For
$e\ne e_*$ the matrix $D+\Theta\,b\otimes b$ is nondegenerate; for $e<e_*$ it has one
positive eigenvalue, and for $e>e_*$ it is negative definite. For $e=e_*$ it is negative
semidefinite, and its kernel is spanned by the vector $D^{-1}b$.
\end{enumerate}
\end{lemma}

\begin{proof}
(a) By \eqref{eq:wall-varpi},
$\partial_J\varpi=T\,D-T'\,(DJ)\otimes(DJ)$ and $\partial_{\mathcal E}\varpi=T'DJ$; on the
branch $DJ=-\sigma b/T$. The determinant of $D+\Theta\,b\otimes b$ is
$\det D\cdot(1+\Theta\,b\cdot D^{-1}b)$.

(b), (c) By Lemma~\ref{lem:wall-k} the sign of\/ $\mathsf k$ is $s_1$, and by
Lemma~\ref{lem:pendulum} the function $\Theta$ decreases from $+\infty$ to $A$. This gives
the assertions about $\mathcal E_0$ as in Lemma~\ref{lem:branch}; in the case (c),
$\mathcal E_0''(e_*)=\mathsf k\,\Theta'(e_*)>0$. If all the signs are $-1$, the matrix $D$
is negative definite. The form $D+\Theta\,b\otimes b$ is negative on the hyperplane
orthogonal to $b$, so it has at most one nonnegative eigenvalue, and the sign of its
determinant is that of $(-1)^l\mathcal E_0'$. Its kernel at $e_*$ consists of the vectors
$\xi$ with $D\xi=-\Theta\,(b\cdot\xi)\,b$.
\end{proof}

As in Section~\ref{ss:active-branches}, in the case \textup{(c)} the point $e_*$ is the
\emph{turning point}, the values $e<e_*$ form the inner part of the branch and the values
$e>e_*$ its outer part; in the case \textup{(b)} we put $e_*=0$
\textup{(}Figure~\ref{fig:wall-branch}\textup{)}.

\input{figures/fig-wall-branch}

\subsection{The return map}\label{ss:wall-return}
We fix $\sigma$. Let\/ $\mathsf K$ be a compact set of pairs $(\mathcal E,J)$ with
$\mathcal E-\frac12J\cdot DJ>0$. For small $\eta$ and\/ $\Psi$ the return map
\[
 \mathcal P=\mathcal P^\sigma_{\mathcal E}:(z,J)\longmapsto(z',J')
\]
of the section $\{x=0\}$ of the level $\mathcal E$, in the direction $\sigma\dot x>0$, is
defined for $(\mathcal E,J)\in\mathsf K$, $z\in\T^l$ as in Section~\ref{ss:active-return}.
It is a map of a domain of\/ $\T^l\times\R^l$. Let $x_e(t)$ be the turn of the pendulum with
the energy $e=\mathcal E-\frac12J\cdot DJ$, and
\begin{equation}\label{eq:wall-Z-int}
 \mathcal Z(z;\mathcal E,J)=\int_0^{T(e)}Z\bigl(z+x_e(t)\,b+t\,DJ\bigr)\,dt ,\qquad
 \bar Z_e(z)=\frac1{T(e)}\int_0^{T(e)}Z\Bigl(z+\bigl(x_e(t)-\tfrac{\sigma t}{T(e)}\bigr)\,b
 \Bigr)\,dt ,
\end{equation}
so that $\mathcal Z=T(e)\,\bar Z_e$ on the branch.

\begin{lemma}[return map]\label{lem:wall-return}
\begin{enumerate}[label=\textup{(\alph*)},leftmargin=*]
\item The return map is exact: $J'\cdot dz'-J\cdot dz=dS$, where $S(z,J)$ is the integral of
$I\,dx+J\cdot dz$ along the turn. In particular it is symplectic.
\item For\/ $\Psi=0$
\[
 z'=z+\varpi(\mathcal E,J)+\eta\,a_1,\qquad J'=J+\eta\,a_2,
\]
where $a_1,a_2$ are analytic functions of $(z,J,\mathcal E,\eta)$ for $z\in\T^l$,
$(\mathcal E,J)\in\mathsf K$, $0\le\eta\le\eta_1$, and
$a_2=-\partial_z\mathcal Z(z;\mathcal E,J)$ for $\eta=0$. The time of the turn is
$T(e)+\eta\,a_3$ with a function $a_3$ of the same kind.
\item $\bar Z_e(z)=\sum_iw_i\,\rho_{e,i}\cos\bigl(2\pi(z_i-\vartheta_{e,i})\bigr)$, where
$\rho_{e,i}\ge\cos(2\pi b_i)>\frac1{\sqrt2}$, $|\vartheta_{e,i}|\le|b_i|$, and the numbers
$\rho_{e,i}$, $\vartheta_{e,i}$ are analytic in $e>0$.
\item For\/ $\Psi=0$ there is a constant $C$, depending on\/ $\mathsf K$ and $\eta_1$, such
that for $0<\eta\le\eta_1$ every eigenvalue $\mu$ of the derivative of\/ $\mathcal P$ at a
point $(z,J)$ with $(\mathcal E,J)\in\mathsf K$ satisfies $|\mu-1|\le C\sqrt\eta$. In
particular, if $C\sqrt\eta<1$, the multipliers of a cycle which corresponds to a fixed point
$(z,J)$ of\/ $\mathcal P$ with $(\mathcal E,J)\in\mathsf K$ have positive real parts, and
none of them is a negative real number.
\end{enumerate}
\end{lemma}

\begin{proof}
The proof of Lemma~\ref{lem:return} applies to (a)--(c); in (c) each harmonic of $Z$ is
averaged separately, and\/ $|b_i|<\frac18$ for all $i$, because $b_1<b_+<\frac18$ and\/
$|b_\perp|<\tau_w$, where we assume $\tau_w\le\frac18$.

(d) By (b) the derivative of\/ $\mathcal P$ at every point is the matrix with the blocks
$1+\eta\,\partial_za_1$, $\partial_J\varpi+\eta\,\partial_Ja_1$ in the first rows and
$\eta\,\partial_za_2$, $1+\eta\,\partial_Ja_2$ in the last ones. We conjugate it by the
matrix $\diag(1,\sqrt\eta)$, that is, we write it in the variables $(z,J/\sqrt\eta)$; the
result is the sum of the unit matrix and of the matrix $\mathsf B$ with the blocks
$\eta\,\partial_za_1$, $\sqrt\eta\,(\partial_J\varpi+\eta\,\partial_Ja_1)$ in the first rows
and $\sqrt\eta\,\partial_za_2$, $\eta\,\partial_Ja_2$ in the last ones. Its norm is at most
$C\sqrt\eta$, where $C$ is determined by the suprema of the first derivatives of $\varpi$,
$a_1$ and $a_2$ on $\T^l\times\mathsf K\times[0,\eta_1]$. The eigenvalues of the unit matrix
plus $\mathsf B$ lie in the disc $|\mu-1|\le\|\mathsf B\|$, and the multipliers of the cycle
are the eigenvalues of the derivative of\/ $\mathcal P$ at its point.
\end{proof}

We put
\[
 a_{e,i}=w_i\,\rho_{e,i}\in\bigl[\tfrac12w_i,\,w_i\bigr] .
\]

\subsection{The selected equilibrium}\label{ss:wall-selected}
The function $\bar Z_e$ has $2^l$ critical points. For $e\ne e_*$ let
\[
 \hat s_1=s_1\sign\mathcal E_0'(e),\qquad\hat s_i=s_i\quad(i\ge2),
\]
and let $z_0(e)\in\T^l$ be the critical point of\/ $\bar Z_e$ with the coordinates
\begin{equation}\label{eq:wall-selected}
 z_{0,i}(e)=\vartheta_{e,i}\ \ \text{if }\hat s_i=1,\qquad
 z_{0,i}(e)=\vartheta_{e,i}+\tfrac12\ \ \text{if }\hat s_i=-1 .
\end{equation}
Thus the $i$-th harmonic has a maximum at $z_0(e)$ if $\hat s_i=1$ and a minimum if
$\hat s_i=-1$, and the Hessian of\/ $\bar Z_e$ at $z_0(e)$ is
$-4\pi^2\diag(\hat s_i\,a_{e,i})$. On the outer part of the branch $\hat s=s$, and on the
inner part $\hat s_1=1$, $\hat s_i=-1$ for $i\ge2$. In the case $l=1$ this is the choice
\eqref{eq:choice-of-extremum}.

\begin{proposition}[regular rotations]\label{prop:wall-regular}
Let $\tau_w\le\frac1{10}b_-^2$, and let\/ $\mathsf K_e\subset(0,\infty)$ be a compact set which
does not contain the turning point. There are $\eta_1>0$ and $\psi_1>0$ such that for $e\in\mathsf K_e$,
$0<\eta\le\eta_1$ and for\/ $\Psi=\eta\Psi_1$ with a spectrum in a given finite set and with
the coefficients of\/ $\Psi_1$ at most $\psi_1$ in absolute value the following holds.
\begin{enumerate}[label=\textup{(\alph*)},leftmargin=*]
\item The map $\mathcal P^\sigma_{\mathcal E}$ with $\mathcal E=\mathcal E_0(e)$ has a fixed
point $(z_c,J_c)$, which is analytic in $e$, $\eta$ and the coefficients of\/ $\Psi_1$,
tends to $(z_0(e),J_0(e))$ as $\eta\to0$, $\psi_1\to0$, and is the only fixed point in a
neighbourhood of this point whose size does not depend on $\eta$.
\item The corresponding orbit $\gamma^\sigma(e)$ is a simple cycle with the winding
$(\sigma,0)$. Its period is $T(e)+O(\eta)$, with the derivatives in $e$, so that
$d\mathcal T/d\mathcal E=T'(e)/\mathcal E_0'(e)+O(\eta)\ne0$.
\item In the variables $(z,p)$, $J=J_c+\sqrt\eta\,p$, the return map of the level
$\mathcal E_0(e)$ is
\begin{equation}\label{eq:wall-regular-step}
 \mathcal P=\id+\sqrt\eta\,X_e+O(\eta),\qquad
 X_e=\bigl(\mathsf M_e\,p,\ -T(e)\,\nabla\bar Z_e(z)\bigr),\qquad
 \mathsf M_e=T(e)\,\bigl(D+\Theta(e)\,b\otimes b\bigr),
\end{equation}
where the remainder is bounded by $C_k(\eta+\psi_1\sqrt\eta)$ in every $C^k$ on the compact
sets of $(z,p)$, uniformly in $e\in\mathsf K_e$. The field $X_e$ is the Hamiltonian field of
the function
\begin{equation}\label{eq:wall-limit-H}
 \mathcal K_e(z,p)=\tfrac12\,p\cdot\mathsf M_e\,p+T(e)\,\bar Z_e(z),
\end{equation}
and the map \eqref{eq:wall-regular-step} is exact with respect to the form $p\cdot dz$.
\end{enumerate}
\end{proposition}

\begin{proof}
(a) As in Proposition~\ref{prop:regular}, a fixed point is a solution of the $2l$ equations
$\varpi+\eta a_1=0$, $a_2=0$. For $\eta=0$, $\Psi_1=0$ and $\mathcal E=\mathcal E_0(e)$ the
point $(z_0(e),J_0(e))$ is a solution, at which the Jacobian matrix with respect to $(z,J)$
has the blocks $0$, $\partial_J\varpi$ in the first rows and\/
$-T\,\partial_z^2\bar Z_e$, $\partial_Ja_2$ in the last ones. Its determinant is, up to the
sign, the product of the determinants of $\partial_J\varpi$ and of
$T\,\partial_z^2\bar Z_e$, which do not vanish by Lemma~\ref{lem:wall-branch}(a) and by the
form of the Hessian.

(b) The orbit crosses the section once in a period, $x$ is monotone on it, and $z$ returns
to its value on the lift. The period is the time of the turn.

(c) This is the expansion of the two relations of Lemma~\ref{lem:wall-return}(b) at the
fixed point, in which $\varpi=-\eta a_1$; the first one gives
$z'-z=\sqrt\eta\,\partial_J\varpi\,p+O(\eta)$. The primitive is
$(S-J_c\cdot(z'-z))/\sqrt\eta$, where $z'-z$ is the increment on the lift.
\end{proof}

The hyperbolicity of the cycles $\gamma^\sigma(e)$ and their homoclinic orbits are
obtained in Section~\ref{sec:wall-regular} from the properties of the field $X_e$. The
matrix of its kinetic part is
\begin{equation}\label{eq:wall-M}
 \mathsf M_e=T(e)\,d\,\bigl(G+\rho\,\mathsf u\otimes\mathsf u\bigr),\qquad
 \mathsf u=\frac b{b_1},\qquad\rho=\rho(e)=\frac{\Theta(e)\,b_1^2}{d} .
\end{equation}
When $e$ ranges over $(0,\infty)$, the number $\rho$ ranges over the interval
$(Ab_1^2/d,\infty)$, and for a large $\rho$ the matrix is far from a diagonal one, however
small the tolerance $\tau_w$ may be, because $\rho\,|\mathsf u_\perp|$ need not be small.
For this reason the field $X_e$ cannot be treated as a small perturbation of a product of
pendulums; this is the subject of Section~\ref{ss:wall-field}.

\section{Exact maps in several dimensions}\label{sec:wall-exact}

In this section the identity of Section~\ref{ss:exact} is extended to exact maps of a space
of dimension $2N$. The invariant manifolds of a saddle are now Lagrangian discs of
dimension $N$, and their intersections are described by a function of $N$ variables. Near a
homoclinic loop of the limit field one can eliminate all the variables but one, and the
remaining function of one variable has the properties of the splitting function of
Section~\ref{ss:exact}.

\subsection{Lagrangian discs and canonical windows}\label{ss:exact-discs}
Let $N\ge1$, and let $\mathcal A$ be an open subset of\/ $\T^N\times\R^N$ or of\/
$\R^N\times\R^N$, with the coordinates $(z,p)$, the form $\lambda=p\cdot dz$ and the
symplectic form $d\lambda=dp\wedge dz$. A map $f:\mathcal A\to\T^N\times\R^N$ of class $C^1$
is \emph{exact} if $f^*\lambda-\lambda=dS$ with a function $S\in C^1(\mathcal A)$; then it
is symplectic.

\begin{lemma}[discs]\label{lem:discs}
Let $f$ be an exact diffeomorphism of\/ $\mathcal A$ onto its image, of class $C^2$, let
$O\in\mathcal A$ be a hyperbolic fixed point of $f$, and let\/ $\mathcal W\subset\mathcal A$
be a connected and simply connected embedded submanifold which contains $O$ and consists of
points whose backward orbits lie in $\mathcal A$ and tend to $O$. Then:
\begin{enumerate}[label=\textup{(\alph*)},leftmargin=*]
\item $\mathcal W$ is isotropic: the form $dp\wedge dz$ vanishes on its tangent spaces.
Hence there is a unique function $\alpha$ on\/ $\mathcal W$ with $d\alpha=\lambda|_{\mathcal W}$
and $\alpha(O)=0$.
\item If\/ $\mathcal W_1\subset\mathcal W$ is connected, contains $O$ and
$f(\mathcal W_1)\subset\mathcal W$, then $\alpha(f(a))=\alpha(a)+S(a)-S(O)$ for
$a\in\mathcal W_1$.
\end{enumerate}
The same holds for the forward orbits, with the same relation in\/ \textup{(b)}.
\end{lemma}

\begin{proof}
(a) Let\/ $\mathcal W^u_{\mathrm{loc}}$ be the local unstable manifold of $O$, the set of the
points whose backward orbits stay in a small closed neighbourhood of $O$. It is an embedded
disc, closed in $\mathcal A$, with $f^{-1}(\mathcal W^u_{\mathrm{loc}})\subset
\mathcal W^u_{\mathrm{loc}}$, and the powers of $f^{-1}$ contract its tangent vectors to zero.
Since the symplectic form is invariant and bounded near $O$, it vanishes on the tangent
spaces of\/ $\mathcal W^u_{\mathrm{loc}}$. The backward orbit of a point of\/ $\mathcal W$
tends to $O$, so it stays in that neighbourhood from some time on; hence\/ $\mathcal W$ is
the union of the sets\/ $\mathcal F_n$ of the points $a\in\mathcal W$ with
$f^{-j}(a)\in\mathcal W^u_{\mathrm{loc}}$ for all $j\ge n$, which are closed in\/
$\mathcal W$. By the theorem of Baire every nonempty open subset of\/ $\mathcal W$ contains a
nonempty open subset\/ $\mathcal V$ of\/ $\mathcal W$ which lies in one of the sets\/
$\mathcal F_n$. The map $f^{-n}$ takes\/ $\mathcal V$ into the embedded disc\/
$\mathcal W^u_{\mathrm{loc}}$, so $Df^{-n}$ maps the tangent spaces of\/ $\mathcal W$ at the
points of\/ $\mathcal V$ into those of\/ $\mathcal W^u_{\mathrm{loc}}$, and the invariant
form vanishes on them. Thus it vanishes on the tangent spaces of\/ $\mathcal W$ at the points
of a dense subset, and by continuity at all the points. Then the form $\lambda|_{\mathcal W}$
is closed, and it has a primitive because\/ $\mathcal W$ is simply connected. (b) On\/
$\mathcal W_1$ we have $d(\alpha\circ f-\alpha)=f^*\lambda-\lambda=dS$, and the constant is
found at $O$.
\end{proof}

If the dimension of\/ $\mathcal W$ is $N$, it is a Lagrangian submanifold. We call such
manifolds \emph{discs}.

Let\/ $\mathsf L_u,\mathsf L_s$ be two Lagrangian subspaces of a symplectic vector space of
dimension $2N$ whose intersection is a line $\R\xi_0$.

\begin{lemma}[canonical coordinates]\label{lem:canonical}
There are linear coordinates $(\mathsf q,\mathsf y,\mathsf p_{\mathsf q},\mathsf p_{\mathsf y})$,
$\mathsf q,\mathsf p_{\mathsf q}\in\R$, $\mathsf y,\mathsf p_{\mathsf y}\in\R^{N-1}$, in which
the symplectic form is $d\mathsf p_{\mathsf q}\wedge d\mathsf q+d\mathsf p_{\mathsf y}\wedge
d\mathsf y$, the vector $\xi_0$ is the first basis vector, and
\[
 \mathsf L_u=\{\mathsf p_{\mathsf q}=0,\ \mathsf p_{\mathsf y}=\mathsf y\},\qquad
 \mathsf L_s=\{\mathsf p_{\mathsf q}=0,\ \mathsf p_{\mathsf y}=-\mathsf y\}.
\]
\end{lemma}

\begin{proof}
The skew-orthogonal complement of $\xi_0$ has the dimension $2N-1$ and contains both
subspaces, hence it is their sum. In the quotient of this complement by $\R\xi_0$, a
symplectic space of dimension $2N-2$, the images $\Lambda_u,\Lambda_s$ of the two subspaces
are transversal Lagrangian subspaces. The symplectic form is a nondegenerate pairing between
them. We take a basis $(e_i)$ of $\Lambda_u$ and the basis $(f_i)$ of $\Lambda_s$ for which
the value of the form $dp\wedge dz$ on the pair $(e_i,f_j)$ is $2\delta_{ij}$; then the
vectors $\frac12(e_i+f_i)$ and $\frac12(e_i-f_i)$ form a symplectic basis in which
$\Lambda_u$ and $\Lambda_s$ have the required form. We lift the vectors $e_i$ to vectors
of\/ $\mathsf L_u$ and the vectors $f_i$ to vectors of\/ $\mathsf L_s$, form the same
combinations of the lifted vectors, and add $\xi_0$ and a vector which is conjugate to
$\xi_0$ and skew-orthogonal to these combinations.
\end{proof}

We write $\mathsf a=(\mathsf q,\mathsf y)$ and
$\mathsf p=(\mathsf p_{\mathsf q},\mathsf p_{\mathsf y})$. Coordinates of this kind in a
neighbourhood of a point of\/ $\mathcal A$, obtained from $(z,p)$ by an affine symplectic
change, are called a \emph{canonical window}; the variables $\mathsf a$ are its
\emph{base}. In a window $\lambda=\mathsf p\cdot d\mathsf a+d\mathsf l$ with a quadratic
function\/ $\mathsf l$, so an exact map $f$ is exact also with respect to the form
$\mathsf p\cdot d\mathsf a$, with the primitive $S+\mathsf l-\mathsf l\circ f$ where both
points lie in the window.

Suppose that in a canonical window two discs $\mathcal W^u,\mathcal W^s$ are graphs
\[
 \mathsf p=u(\mathsf a),\qquad\mathsf p=v(\mathsf a),\qquad\mathsf a\in\mathsf B ,
\]
over a product\/ $\mathsf B$ of an interval\/ $\mathsf I$ of the variable $\mathsf q$ and of
a ball of the variable $\mathsf y$. Since the discs are Lagrangian, $u$ and $v$ are
gradients, and
\[
 u-v=\partial_{\mathsf a}B
\]
for a function $B$ on\/ $\mathsf B$, the difference of the primitives of the form
$\mathsf p\cdot d\mathsf a$ on the two discs. The points of intersection of the discs over\/
$\mathsf B$ are the critical points of $B$, and the intersection is transversal if and only
if the critical point is nondegenerate. Suppose that the matrix
$\partial_{\mathsf y}^2B$ is invertible on\/ $\mathsf B$ and that the equation
$\partial_{\mathsf y}B(\mathsf q,\mathsf y)=0$ has for every $\mathsf q\in\mathsf I$ exactly
one solution $\mathsf y=Y(\mathsf q)$ in the ball. We put
\begin{equation}\label{eq:g-def}
 g(\mathsf q)=\partial_{\mathsf q}B\bigl(\mathsf q,Y(\mathsf q)\bigr)
 =\frac{d}{d\mathsf q}\,B\bigl(\mathsf q,Y(\mathsf q)\bigr) .
\end{equation}
For $N=1$ there is no variable $\mathsf y$, and $g=u-v$ is the splitting function of
Section~\ref{ss:exact}; the case $N=2$ is shown in Figure~\ref{fig:canonical-window}.

\input{figures/fig-canonical-window}

\begin{lemma}\label{lem:g-zeros}
In this situation the zeros of $g$ in\/ $\mathsf I$ correspond to the points of
intersection of the two discs over\/ $\mathsf B$. At a zero $\mathsf q_*$ the derivative
$g'(\mathsf q_*)$ is the Schur complement of the block $\partial_{\mathsf y}^2B$ in the
Hessian of $B$. Hence the intersection is transversal if the zero is simple, and if
$g'(\mathsf q_*)=0$, the tangent spaces of the two discs at this point have exactly one
common line, whose projection to the base is spanned by $(1,Y'(\mathsf q_*))$.
\end{lemma}

\begin{proof}
A critical point of $B$ lies on the curve $\mathsf y=Y(\mathsf q)$, and on this curve
$\partial_{\mathsf a}B=(g,0)$. Differentiating \eqref{eq:g-def} and the identity
$\partial_{\mathsf y}B(\mathsf q,Y(\mathsf q))=0$ we get
$g'=\partial^2_{\mathsf q}B-\partial_{\mathsf q}\partial_{\mathsf y}B\,
(\partial_{\mathsf y}^2B)^{-1}\partial_{\mathsf y}\partial_{\mathsf q}B$. The common tangent
vectors of the two graphs over a base vector $\xi$ are given by the kernel of the Hessian,
which is trivial if $g'\ne0$ and is spanned by $(1,Y')$ otherwise.
\end{proof}

The condition
\begin{equation}\label{eq:M}
 g(\mathsf q)=g'(\mathsf q)=g''(\mathsf q)=0
\end{equation}
is the analogue of the triple zero \eqref{eq:triple}. The next lemma allows us to detect it
without constructing the window.

\begin{lemma}[tangent curves]\label{lem:inner-full}
Let $B$ be of class $C^4$ in the situation described above, and let $c_u(t)$, $c_s(t)$,
$|t|<t_0$, be curves of class $C^1$ on the discs $\mathcal W^u$ and $\mathcal W^s$ over\/
$\mathsf B$ such that
\[
 |c_u(t)-c_s(t)|\le C\,|t|^3 ,
\]
and the derivative at $t=0$ of the coordinate $\mathsf q$ of $c_u(t)$ is not zero. Then
\eqref{eq:M} holds at the value $\mathsf q_*$ of this coordinate at $t=0$.
\end{lemma}

\begin{proof}
Let $\mathsf a_u(t)$ and $\mathsf a_s(t)$ be the bases of the two points. Their momenta are
$u(\mathsf a_u(t))$ and $v(\mathsf a_s(t))$, so
\[
 \partial_{\mathsf a}B(\mathsf a_u(t))=\bigl[u(\mathsf a_u(t))-v(\mathsf a_s(t))\bigr]
 +\bigl[v(\mathsf a_s(t))-v(\mathsf a_u(t))\bigr]=O(|t|^3).
\]
In particular $\partial_{\mathsf y}B=O(|t|^3)$ at the point
$\mathsf a_u(t)=(\mathsf q(t),\mathsf y(t))$; since $\partial_{\mathsf y}^2B$ is invertible,
$\mathsf y(t)-Y(\mathsf q(t))=O(|t|^3)$, and therefore
$g(\mathsf q(t))=\partial_{\mathsf q}B(\mathsf a_u(t))+O(|t|^3)=O(|t|^3)$. Since
$\mathsf q'(0)\ne0$, this means that $g(\mathsf q)=O(|\mathsf q-\mathsf q_*|^3)$, and $g$ is
of class $C^2$.
\end{proof}

The curves of the lemma will be arcs of invariant curves which lie in an invariant
submanifold of a smaller dimension. The following elementary fact shows how the tangent
spaces of the discs are recovered from those of such arcs.

\begin{lemma}[complementary directions]\label{lem:complementary}
Let\/ $\mathsf T$ be a vector space of dimension $2N$, $\mathsf T_0\subset\mathsf T$ a
subspace of dimension $2N'$, and let
\[
 \mathsf L_u=\mathsf L_u^0\oplus\mathsf E^u,\qquad\mathsf L_s=\mathsf L_s^0\oplus\mathsf E^s
\]
be subspaces of dimension $N$, where $\mathsf L_u^0,\mathsf L_s^0\subset\mathsf T_0$ have the
dimension $N'$ and\/ $\mathsf T=\mathsf T_0\oplus\mathsf E^u\oplus\mathsf E^s$. Then
$\mathsf L_u\cap\mathsf L_s=\mathsf L_u^0\cap\mathsf L_s^0$. In particular, if\/
$\mathsf L_u^0$ and\/ $\mathsf L_s^0$ are transversal in\/ $\mathsf T_0$, then\/
$\mathsf L_u$ and\/ $\mathsf L_s$ are transversal in\/ $\mathsf T$, and if\/
$\mathsf L_u^0\cap\mathsf L_s^0$ is a line, then\/ $\mathsf L_u\cap\mathsf L_s$ is the same
line.
\end{lemma}

\begin{proof}
If $\xi_u+e_u=\xi_s+e_s$ with $\xi_u\in\mathsf L_u^0$, $\xi_s\in\mathsf L_s^0$,
$e_u\in\mathsf E^u$, $e_s\in\mathsf E^s$, then $(\xi_u-\xi_s)+e_u-e_s=0$ is a decomposition
of zero in the direct sum, so $e_u=e_s=0$ and $\xi_u=\xi_s$.
\end{proof}

\subsection{Windows near a loop}\label{ss:exact-window}
Let $\mathcal K$ be a function of class $C^8$ on $\mathcal A$ and $X$ its Hamiltonian
field, $\dot z=\partial_p\mathcal K$, $\dot p=-\partial_z\mathcal K$. We assume:
\begin{enumerate}[label=\textup{(X\arabic*)},leftmargin=*]
\item\label{X1} $O\in\mathcal A$ is an equilibrium of $X$ at which the linear part of $X$ has
no eigenvalues on the imaginary axis; $\Gamma\subset\mathcal A$ is an orbit of $X$ which is
homoclinic to $O$; and the loop $\Gamma$ is \emph{transverse in the level}: at a point
$a\in\Gamma$, and hence at every point of\/ $\Gamma$, the tangent spaces of the unstable and
of the stable manifold of $O$ have only the line $\R X(a)$ in common.
\item\label{X2} $f_\varsigma:\mathcal A\to\T^N\times\R^N$, $0<\varsigma\le\varsigma_0$, are
exact maps of class $C^6$ such that
$\varsigma^{-1}\|f_\varsigma-\id-\varsigma X\|_{C^6(\mathcal A)}\to0$ as $\varsigma\to0$.
\item\label{X3disc} $a_0$ is a point of\/ $\Gamma$, and $\mathcal A$ contains closed discs
$\mathbb D^u\subset W^u(O)$ and $\mathbb D^s\subset W^s(O)$ of dimension $N$ which contain
$O$ and $a_0$ in their interiors and satisfy $\phi^{-t}(\mathbb D^u)\subset\mathbb D^u$ and
$\phi^t(\mathbb D^s)\subset\mathbb D^s$ for $t\ge0$; here $W^u(O)$ and $W^s(O)$ are the
unstable and the stable manifold of $O$, and $\phi^t$ is the flow of $X$.
\end{enumerate}
The stable and the unstable manifold of $O$ have the dimension $N$ and are Lagrangian; they
lie in the level of $\mathcal K$ which contains $O$. Discs as in \ref{X3disc} exist in these
manifolds: if\/ $\mathbb D$ is the part of the local unstable manifold of $O$ over a small
closed ball of the unstable subspace $E^u$ of the linear part $L$ of $X$ at $O$, in a
Euclidean norm with $\langle L\xi,\xi\rangle>0$ for $0\ne\xi\in E^u$, then
$\phi^{-t}(\mathbb D)\subset\mathbb D$ for $t\ge0$, and\/ $\mathbb D^u=\phi^T(\mathbb D)$ has
the required properties if $\phi^{-T}(a_0)$ is an interior point of\/ $\mathbb D$; similarly
for $\mathbb D^s$. Thus \ref{X3disc} requires that $\mathcal A$ contain the parts of the
invariant manifolds of $O$ which are swept out by small local discs in the time in which
these reach $a_0$; in general these parts do not lie in a small neighbourhood of
$O\cup\Gamma$. For small $\varsigma$ the maps $f_\varsigma$ are diffeomorphisms of every
compact part of $\mathcal A$ onto its image; when necessary we replace $\mathcal A$ by a
relatively compact open subset which contains $\mathbb D^u\cup\mathbb D^s$, and hence $O$
and\/ $\Gamma$. The loop may wind around the cylinder; it is essential that the primitive of
$f_\varsigma$ is a function on the whole $\mathcal A$, which contains $O$ and $\Gamma$.

\begin{proposition}[windows in several dimensions]\label{prop:window}
Assume \ref{X1}--\ref{X3disc}. There are a canonical window on a
neighbourhood $\mathcal N$ of $a_0$, in which $a_0$ is the origin and $X(a_0)$ is a positive
multiple of the first basis vector, intervals\/ $\mathsf I'\subset\mathsf I$ around zero, a
ball of the variable $\mathsf y$, and numbers $\varsigma_1>0$, $C>c>0$ such that for
$\varsigma\le\varsigma_1$ the following holds, with\/ $\mathsf B$ the product of\/
$\mathsf I$ and of the ball.
\begin{enumerate}[label=\textup{(\alph*)},leftmargin=*]
\item The map $f_\varsigma$ has exactly one fixed point $O_\varsigma$ near $O$; it is
hyperbolic, with $N$ multipliers inside the unit circle and $N$ outside.
\item There are discs $\mathcal W^u_\varsigma$ and $\mathcal W^s_\varsigma$ in the unstable
and in the stable manifold of $O_\varsigma$, obtained from the local ones by a number of
steps of order $1/\varsigma$, whose parts in $\mathcal N$ are graphs
$\mathsf p=u_\varsigma(\mathsf a)$, $\mathsf p=v_\varsigma(\mathsf a)$ over\/ $\mathsf B$ of
class $C^4$. As $\varsigma\to0$ they converge in $C^3$ to the graphs $u_0,v_0$ of the
unstable and of the stable manifold of $O$. The function $B_\varsigma$ with
$\partial_{\mathsf a}B_\varsigma=u_\varsigma-v_\varsigma$ satisfies the assumptions made
before \eqref{eq:g-def}, so the functions $Y_\varsigma$ and $g_\varsigma$ are defined on\/
$\mathsf I$, and $g_\varsigma\to0$ in $C^2(\mathsf I)$.
\item For every $\mathsf q\in\mathsf I'$ the image under $f_\varsigma$ of the point
$(\mathsf a,u_\varsigma(\mathsf a))$ with $\mathsf a=(\mathsf q,Y_\varsigma(\mathsf q))$ lies
on the graph of $u_\varsigma$, its base is a point $(\hat{\mathsf q},\hat{\mathsf y})$ with
$c\,\varsigma\le\hat{\mathsf q}-\mathsf q\le C\varsigma$, and
\begin{equation}\label{eq:window-identity}
 \Bigl|\int_{\mathsf q}^{\hat{\mathsf q}}g_\varsigma(s)\,ds\Bigr|
 \le C\,\varsigma\,|g_\varsigma(\mathsf q)|^2 .
\end{equation}
\item For every $\mathsf q\in\mathsf I'$ the function $g_\varsigma$ has a zero in
$[\mathsf q,\hat{\mathsf q}]$. If no point of\/ $\mathsf I$ satisfies \eqref{eq:M}, then
$g_\varsigma$ has a simple zero in\/ $\mathsf I$.
\item A zero of $g_\varsigma$ is a point of an orbit which is homoclinic to $O_\varsigma$.
At a simple zero the two discs are transversal. At a zero with $g_\varsigma'=0$ their
tangent spaces have exactly one common line.
\end{enumerate}
\end{proposition}

\begin{proof}
(a) This is Proposition~\ref{prop:saddle-step}(a). The numbers of the multipliers are those
of the eigenvalues of the linear part of $X$ in the two half-planes, which are equal because
the field is Hamiltonian.

(b) Let $W^u_\rho$, $W^s_\rho$ be the sets of Proposition~\ref{prop:saddle-step}(b) with
$k=4$; recall that $f_\varsigma^{-1}(W^u_{\rho})\subset W^u_{\rho}$ and
$f_\varsigma(W^s_\rho)\subset W^s_\rho$ by their definition. Let $\rho'\le\rho/2$ be so
small that the parts over the balls of radius $\rho'$ of the graphs which contain these
sets lie in the $\rho/2$-neighbourhood of $O_\varsigma$ for all small $\varsigma$; this is
possible because the graphs are bounded in $C^1$ uniformly in $\varsigma$. The discs
$\phi^{-t}(\mathbb D^u)$ and $\phi^t(\mathbb D^s)$ of \ref{X3disc} tend to $O$ as
$t\to\infty$, because they are compact and invariant, and they contain neighbourhoods of $O$
in the invariant manifolds, in which the flow contracts towards $O$ in the corresponding
direction of time. Hence there are $T_u,T_s>0$ such that the discs
$\mathbb D^u_0=\phi^{-T_u}(\mathbb D^u)$ and $\mathbb D^s_0=\phi^{T_s}(\mathbb D^s)$ lie in
the parts over the balls of radius $\rho'$ of the local unstable and stable manifolds of
$O$. They contain $O$ and the point $\phi^{-T_u}(a_0)$, respectively the point
$\phi^{T_s}(a_0)$, in their interiors, and by the invariance in \ref{X3disc}
\begin{equation}\label{eq:window-domain}
 \phi^t\bigl(\mathbb D^u_0\bigr)\subset\mathbb D^u\quad(0\le t\le T_u),\qquad
 \phi^{-t}\bigl(\mathbb D^s_0\bigr)\subset\mathbb D^s\quad(0\le t\le T_s).
\end{equation}
Let\/ $\mathbb D^{u\prime}_0$ and\/ $\mathbb D^{s\prime}_0$ be closed discs in the interiors
of\/ $\mathbb D^u_0$ and\/ $\mathbb D^s_0$ which contain the same two points in their
interiors. For $\varsigma>0$ let\/
$\mathbb D^u_\varsigma\supset\mathbb D^{u\prime}_\varsigma$ and\/
$\mathbb D^s_\varsigma\supset\mathbb D^{s\prime}_\varsigma$ be the parts of the graphs which
contain $W^u_\rho$ and $W^s_\rho$ over the projections of these four discs to the unstable
and to the stable subspace, respectively. All these sets are discs of class $C^4$ with
uniform bounds, and they lie in the $\rho/2$-neighbourhood of $O_\varsigma$. A step moves
every point by at most $C\varsigma$, and the projections of the smaller discs have positive
distances from the complements of the projections of the larger ones. Hence for small
$\varsigma$
\begin{equation}\label{eq:window-nested}
 f_\varsigma\bigl(\mathbb D^{u\prime}_\varsigma\bigr)\subset\mathbb D^u_\varsigma,\qquad
 f_\varsigma\bigl(\mathbb D^{s\prime}_\varsigma\bigr)\subset\mathbb D^s_\varsigma .
\end{equation}
Indeed, the image of a point of\/ $\mathbb D^{u\prime}_\varsigma$ lies in the
$\rho$-neighbourhood of $O_\varsigma$ together with its backward orbit, which passes
through a point of\/ $W^u_\rho$; so it belongs to $W^u_\rho$ and therefore to the graph,
over a point at a distance at most $C\varsigma$ from the projection of\/
$\mathbb D^{u\prime}_0$, which lies in the projection of\/ $\mathbb D^u_0$. The image of a
point of\/ $\mathbb D^{s\prime}_\varsigma$ belongs to $W^s_\rho$ and lies over a point of the
projection of\/ $\mathbb D^s_0$, for the same reason.

By Proposition~\ref{prop:saddle-step}(c), as $\varsigma\to0$ these discs converge in $C^3$
to\/ $\mathbb D^u_0\supset\mathbb D^{u\prime}_0$ and\/
$\mathbb D^s_0\supset\mathbb D^{s\prime}_0$, as graphs over the same sets. We put
\[
 \mathcal W^u_\varsigma=f_\varsigma^{\,i_u}\bigl(\mathbb D^u_\varsigma\bigr),\qquad
 \mathcal W^s_\varsigma=f_\varsigma^{-i_s}\bigl(\mathbb D^s_\varsigma\bigr),\qquad
 i_u=\lfloor T_u/\varsigma\rfloor,\quad i_s=\lfloor T_s/\varsigma\rfloor ,
\]
and denote by $\mathcal W^{u\prime}_\varsigma\subset\mathcal W^u_\varsigma$ and
$\mathcal W^{s\prime}_\varsigma\subset\mathcal W^s_\varsigma$ the images of the smaller discs
under the same powers of the map. By \eqref{eq:window-nested},
\begin{equation}\label{eq:window-step}
 f_\varsigma\bigl(\mathcal W^{u\prime}_\varsigma\bigr)\subset\mathcal W^u_\varsigma,\qquad
 f_\varsigma\bigl(\mathcal W^{s\prime}_\varsigma\bigr)\subset\mathcal W^s_\varsigma .
\end{equation}
By \eqref{eq:window-domain} the sets $\phi^t(\mathbb D^u_0)$, $0\le t\le T_u$, and
$\phi^{-t}(\mathbb D^s_0)$, $0\le t\le T_s$, lie in $\mathcal A$. Hence
Lemma~\ref{lem:powers}, applied to the compact sets\/ $\mathbb D^u_0$ and\/ $\mathbb D^s_0$,
shows that the powers of the maps in the definition are defined on the discs, and, together
with the convergence of the discs, that $\mathcal W^u_\varsigma$, $\mathcal W^s_\varsigma$
converge in $C^3$, as parametrized discs, to the images
$\mathcal W^u_0=\phi^{T_u}(\mathbb D^u_0)=\mathbb D^u$ and
$\mathcal W^s_0=\phi^{-T_s}(\mathbb D^s_0)=\mathbb D^s$, and that the smaller discs converge
to the images of\/ $\mathbb D^{u\prime}_0$ and\/ $\mathbb D^{s\prime}_0$; all the limits are
embedded discs which contain $a_0$ in their interiors. By Lemma~\ref{lem:discs} all these
discs are Lagrangian.

By \ref{X1} the tangent spaces of\/ $\mathcal W^u_0$ and $\mathcal W^s_0$ at $a_0$
intersect in the line of $X(a_0)$. We take the coordinates of
Lemma~\ref{lem:canonical} for these two subspaces, with the origin at $a_0$. In a small
neighbourhood $\mathcal N$ of $a_0$ the limit discs are graphs
$\mathsf p=u_0(\mathsf a)$, $\mathsf p=v_0(\mathsf a)$, where the derivatives of $u_0$ and
$v_0$ at the origin are the matrices $\diag(0,1)$ and $\diag(0,-1)$ in the blocks
$(\mathsf q,\mathsf y)$; the parts of the discs in $\mathcal N$ consist of one sheet
each, because the discs are embedded, and they lie in the smaller limit discs, because
$a_0$ is an interior point of the latter. Both discs contain the arc of\/ $\Gamma$ through
$a_0$, on which $u_0=v_0$. Hence for the function $B_0$ with
$\partial_{\mathsf a}B_0=u_0-v_0$ the block $\partial^2_{\mathsf y}B_0$ is close to twice the
unit matrix if\/ $\mathsf B$ is small, the solution $Y_0(\mathsf q)$ of
$\partial_{\mathsf y}B_0=0$ is the projection of the arc of\/ $\Gamma$ to the base, and
$g_0=0$. For small $\varsigma$ the parts of\/ $\mathcal W^u_\varsigma$,
$\mathcal W^s_\varsigma$ in $\mathcal N$ are graphs over\/ $\mathsf B$ which converge to
$u_0,v_0$ in $C^3$ and lie in the smaller discs $\mathcal W^{u\prime}_\varsigma$,
$\mathcal W^{s\prime}_\varsigma$; this gives the assertions about $B_\varsigma$,
$Y_\varsigma$ and $g_\varsigma$.

(c) We work in the window and omit the index $\varsigma$. Let $\widetilde S$ be the
primitive of $f$ with respect to the form $\mathsf p\cdot d\mathsf a$, and let
$\alpha_u,\alpha_s$ be the primitives of this form on the two discs; they differ from the
functions $\alpha$ of Lemma~\ref{lem:discs} by the function\/ $\mathsf l$ of the window, and
as functions of the base they satisfy $\partial_{\mathsf a}\alpha_u=u$,
$\partial_{\mathsf a}\alpha_s=v$, $B=\alpha_u-\alpha_s$. Let $\mathsf q\in\mathsf I'$,
$\mathsf a=(\mathsf q,Y(\mathsf q))$. The points $a_u=(\mathsf a,u(\mathsf a))$ and
$a_s=(\mathsf a,v(\mathsf a))$ differ by the vector $(g(\mathsf q),0)$ of the momenta. These
points belong to the smaller discs. By \eqref{eq:window-step} their images belong to
$\mathcal W^u$ and to $\mathcal W^s$ respectively; since a step moves a point by at most
$C\varsigma$, the images lie in $\mathcal N$, that is, on the graph of $u$ and on the graph
of $v$ over\/ $\mathsf B$. By Lemma~\ref{lem:discs}(b), applied to the discs
$\mathcal W^{u\prime}\subset\mathcal W^u$ and $\mathcal W^{s\prime}\subset\mathcal W^s$,
\[
 \alpha_u(f(a_u))-\alpha_u(a_u)=\widetilde S(a_u)-S(O_\varsigma),\qquad
 \alpha_s(f(a_s))-\alpha_s(a_s)=\widetilde S(a_s)-S(O_\varsigma),
\]
with the same constant for the two discs. Let
\[
 (Q_t,P_t)=f\bigl(\mathsf a,\,v(\mathsf a)+t\,(g(\mathsf q),0)\bigr),\qquad0\le t\le1,
\]
be the image of the vertical segment between $a_s$ and $a_u$. Then
$\widetilde S(a_u)-\widetilde S(a_s)=\int_0^1P_t\cdot\partial_tQ_t\,dt$, because the base is
constant on the segment, and
$\alpha_s(Q_1)-\alpha_s(Q_0)=\int_0^1v(Q_t)\cdot\partial_tQ_t\,dt$. Subtracting, we obtain
\begin{equation}\label{eq:window-B}
 B(Q_1)-B(\mathsf a)=\int_0^1\bigl(P_t-v(Q_t)\bigr)\cdot\partial_tQ_t\,dt .
\end{equation}
The bracket vanishes for $t=0$. Since the derivative of $f$ is
$\id+\varsigma DX+o(\varsigma)$, we have $\partial_tQ_t=O(\varsigma|g|)$ and
$\partial_tP_t=(g,0)+O(\varsigma|g|)$, where $g=g(\mathsf q)$; hence the bracket is
$t\,(g,0)+O(\varsigma|g|)$, and the right-hand side of \eqref{eq:window-B} is
$O(\varsigma|g|^2)$. For $t=1$ the bracket is
$u(Q_1)-v(Q_1)=\partial_{\mathsf a}B(Q_1)$, so
$\partial_{\mathsf y}B(Q_1)=O(\varsigma|g|)$. Writing
$Q_1=(\hat{\mathsf q},\hat{\mathsf y})$ and using the invertibility of
$\partial_{\mathsf y}^2B$ we get
$\hat{\mathsf y}-Y(\hat{\mathsf q})=O(\varsigma|g|)$, and since
$\partial_{\mathsf y}B$ vanishes at the point $(\hat{\mathsf q},Y(\hat{\mathsf q}))$,
\[
 B(Q_1)=B\bigl(\hat{\mathsf q},Y(\hat{\mathsf q})\bigr)+O(\varsigma^2|g|^2).
\]
By \eqref{eq:g-def} the difference
$B(\hat{\mathsf q},Y(\hat{\mathsf q}))-B(\mathsf q,Y(\mathsf q))$ is the integral of $g$,
which gives \eqref{eq:window-identity}. The bounds for $\hat{\mathsf q}-\mathsf q$ hold
because the first component of $X$ in the window is positive near $a_0$.

(d) Suppose that $g$ has no zero in $[\mathsf q,\hat{\mathsf q}]$, and let
$M_1=1+\sup|g'|$. As in the proof of Lemma~\ref{lem:splitting}(a), the left-hand side of
\eqref{eq:window-identity} is at least
$\frac12|g(\mathsf q)|\min\{c\,\varsigma,|g(\mathsf q)|/(2M_1)\}$. If the minimum is the
first number, we get $|g(\mathsf q)|\ge c/(2C)$, and if it is the second one,
$1\le4M_1C\varsigma$; both are impossible for small $\varsigma$, since $g\to0$ in $C^1$. Let
$\mathsf q_0\in\mathsf I'$ be a zero. Then the two discs meet at the point over
$(\mathsf q_0,Y(\mathsf q_0))$, the image of this point is again a common point, and
\eqref{eq:window-B} shows that the integral of $g$ over
$[\mathsf q_0,\hat{\mathsf q}_0]$ vanishes. If no zero of $g$ satisfies \eqref{eq:M}, the
zeros are isolated and of order at most two, so $g$ changes its sign on this interval, at a
zero of an odd order, which is simple.

(e) follows from Lemma~\ref{lem:g-zeros}.
\end{proof}

\begin{remark}\label{rem:window}
\begin{enumerate}[label=\textup{(\arabic*)},leftmargin=*]
\item As in Remark~\ref{rem:saddle-step}(2), the proposition holds for sequences of maps
with steps tending to zero. Suppose that the maps and the field depend on parameters which
range in a compact set, that the field depends continuously on the parameters in
$C^6(\mathcal A)$, that \ref{X1}--\ref{X3disc} hold for every value of the parameters, with
an equilibrium $O$, a loop\/ $\Gamma$ and a point $a_0\in\Gamma$ which depend continuously on
the parameters \textup{(}near a value at which the loop is transverse in the level,
Lemma~\ref{lem:loop-persist} below provides such a choice\textup{)}, and that the convergence
in \ref{X2} is uniform. Then every value of the parameters has a neighbourhood in which one
window serves all the values of the parameters, with the same numbers $\varsigma_1$, $c$,
$C$. Indeed, the proof uses the discs of \ref{X3disc} only through the compact sets on the
left-hand sides of \eqref{eq:window-domain}, which have to lie in $\mathcal A$; if the times
$T_u,T_s$ and the projections of the four local discs are kept, these sets depend
continuously on the parameters, so for the nearby values they lie in $\mathcal A$, and the
inequalities used in the proof hold with a margin. By the
compactness, there are finitely many windows and closed sets which cover the set of the
parameters such that each window serves a neighbourhood of one of the closed sets. A
threshold which is uniform with respect to several small quantities is obtained by
contradiction, as before.
\item For a fixed map which is of class $C^6$ in the point and in parameters, the functions
$u,v,B,Y$ and $g$ are of class $C^3$ in all the variables, by
Proposition~\ref{prop:saddle-step}(b) with $k=4$; in a fixed window the conclusions
\textup{(c)}--\textup{(e)} hold for all the maps which are close to it, because they follow
from strict inequalities and from the exactness.
\item The identity \eqref{eq:window-B} is exact, and \eqref{eq:window-identity} involves no
lower bound for the splitting of the two discs.
\end{enumerate}
\end{remark}

\subsection{Variation of the reduced function}\label{ss:exact-variation}
We return to a Hamiltonian system and record how the function $g$ changes with the
potential. Let\/ $\mathsf H$ be a Hamiltonian on $\T^{N+1}\times\R^{N+1}$ with the angles
$(x,z)$, $z\in\T^N$, and the momenta $(I,J)$; let $W$ be a function on $\T^{N+1}$ and\/
$\mathsf H_\varepsilon=\mathsf H+\varepsilon W$. On the section $\{x=x_0\}$ of a level
$\mathcal E$ we use the coordinates $(z,J)$, in which the restriction of the form
$I\,dx+J\cdot dz$ is $J\cdot dz$, and a canonical window $(\mathsf a,\mathsf p)$, obtained
from $(z,J)$ by an affine symplectic change which does not depend on $\varepsilon$. Suppose
that:
\begin{itemize}[leftmargin=*]
\item there is a family of leaves $\Phi_\varepsilon$ in the sense of
Section~\ref{ss:variation}, of dimension $N+1$, whose traces on the section are graphs
$\mathsf p=u_\varepsilon(\mathsf a)$ over a set\/ $\mathsf B$ of the base: there are functions
$t_\varepsilon(\mathsf a)$, $a_\varepsilon(\mathsf a)$ of class $C^2$ in
$(\mathsf a,\varepsilon)$ such that the point
$\Phi_\varepsilon(t_\varepsilon(\mathsf a),a_\varepsilon(\mathsf a))$ lies on the section and
has the coordinates $(\mathsf a,u_\varepsilon(\mathsf a))$ in the window;
\item there is a Lagrangian graph $\mathsf p=v(\mathsf a)$ over\/ $\mathsf B$ which does not
depend on $\varepsilon$.
\end{itemize}
Let $F_W(\mathsf a)$ be the integral of $W$ along the orbit of the leaf $\Phi_0$ which
arrives at the point of the section over $\mathsf a$, from the time $t_0$ of the condition
\ref{L3} to the time of the arrival.

\begin{lemma}[variation of the reduced function]\label{lem:g-variation}
Let $B_\varepsilon$ be a function with
$\partial_{\mathsf a}B_\varepsilon=u_\varepsilon-v$ which is of class $C^1$ in
$\varepsilon$, and let $Y_\varepsilon$, $g_\varepsilon$ be defined as in \eqref{eq:g-def}.
Then at $\varepsilon=0$, up to an additive constant in the first formula,
\[
 \partial_\varepsilon B_\varepsilon(\mathsf a)=-F_W(\mathsf a),\qquad
 \partial_\varepsilon g_\varepsilon(\mathsf q)
 =-\frac{d}{d\mathsf q}\,F_W\bigl(\mathsf q,Y_0(\mathsf q)\bigr).
\]
\end{lemma}

\begin{proof}
Let $\mathcal S_\varepsilon$ be the primitive of the leaf, as in Lemma~\ref{lem:variation},
and let $\alpha_\varepsilon(\mathsf a)$ be the value of $\mathcal S_\varepsilon-\mathsf l$ at
the point of the trace over $\mathsf a$, where $\mathsf l$ is the function of the window.
Then $\partial_{\mathsf a}\alpha_\varepsilon=u_\varepsilon$. The derivative with respect to
$\varepsilon$ of the point of the trace over a fixed base $\mathsf a$ is a vector on which
$dx$ and $d\mathsf a$ vanish; hence the form
$I\,dx+J\cdot dz-d\mathsf l=I\,dx+\mathsf p\cdot d\mathsf a$ vanishes on it, and the
argument of Corollary~\ref{cor:variation} gives
$\partial_\varepsilon\alpha_\varepsilon(\mathsf a)=-F_W(\mathsf a)$. This is the first
formula. Differentiating $B_\varepsilon(\mathsf q,Y_\varepsilon(\mathsf q))$ with respect
to $\varepsilon$ we get
$\partial_\varepsilon B_\varepsilon(\mathsf q,Y_0(\mathsf q))$, because
$\partial_{\mathsf y}B_0$ vanishes on the curve $\mathsf y=Y_0(\mathsf q)$; the derivative
of this relation with respect to $\mathsf q$ is the second formula, by \eqref{eq:g-def}.
\end{proof}

Thus the variations of the three quantities in \eqref{eq:M} are the first three derivatives
of the function $F_W$ along the curve $\mathsf a=(\mathsf q,Y_0(\mathsf q))$ of the base,
exactly as in Lemma~\ref{lem:rank}, where this curve was the whole base.

\section{The regular rotations of the wall model}\label{sec:wall-regular}

In this section we prove that the cycles $\gamma^\sigma(e)$ of
Proposition~\ref{prop:wall-regular} are hyperbolic in their levels and have windows in the
sense of Proposition~\ref{prop:window}, and we treat the far end of the branch. The main
point is a property of the limit fields \eqref{eq:wall-limit-H} which holds for all the
values of the parameter $\rho$ of \eqref{eq:wall-M} with one and the same tolerance.

\subsection{Persistence of loops}\label{ss:wall-loops-general}
Let $\mathcal D$ be an open subset of\/ $\T^N\times\R^N$ or of\/ $\R^{2N}$. Let $X$ be a
vector field of class $C^1$ on $\mathcal D$ with a first integral\/ $\mathsf h$ of class
$C^1$, let $O$ be an equilibrium of $X$ which is hyperbolic with stable and unstable
manifolds of dimension $N$, and let\/ $\Gamma\subset\mathcal D$ be an orbit homoclinic to
$O$. We say that the loop $\Gamma$ is \emph{transverse in the level} if at a point
$a_0\in\Gamma$
\begin{equation}\label{eq:loop-transverse}
 d\mathsf h(a_0)\ne0\qquad\text{and}\qquad
 T_{a_0}W^u(O)\cap T_{a_0}W^s(O)=\R\,X(a_0) .
\end{equation}
Both manifolds lie in the level of\/ $\mathsf h$ through $O$, so their tangent spaces at
$a_0$ lie in the kernel of $d\mathsf h(a_0)$ and together span it. For a Hamiltonian field
and its Hamiltonian this is the property required in \ref{X1}; the first condition in
\eqref{eq:loop-transverse} then holds automatically.

\begin{lemma}[persistence of a loop]\label{lem:loop-persist}
Let $X_n$ be vector fields on $\mathcal D$ with first integrals\/ $\mathsf h_n$ such that
$X_n\to X$ and\/ $\mathsf h_n\to\mathsf h$ in $C^1(\mathcal D)$. If the loop\/ $\Gamma$ of
$X$ is transverse in the level, then for all large $n$ the field $X_n$ has a hyperbolic
equilibrium $O_n\to O$ and a homoclinic orbit\/ $\Gamma_n$ of $O_n$ which is transverse in
the level and tends to\/ $\Gamma$. This orbit is locally unique: there is a neighbourhood of
$a_0$ in which, for large $n$, the traces on a section through $a_0$ of the unstable and of
the stable manifold of $O_n$, transported from the local ones in bounded times, have exactly
one common point. Consequently, if a field and its first integral depend continuously in
$C^1(\mathcal D)$ on a parameter, then a loop which is transverse in the level for one value
of the parameter is included in a family of such loops which depends continuously on the
parameter near this value.
\end{lemma}

\begin{proof}
The equilibrium $O$ is a nondegenerate zero of $X$, so it continues to hyperbolic equilibria
$O_n\to O$, whose local stable and unstable manifolds converge in $C^1$ to those of $O$. This
is the continuous dependence in $C^1$ of the stable and the unstable manifold of a hyperbolic
fixed point on the map \cite[Theorem~5.1]{HPS77}, applied to the time-one maps of the flows,
written in coordinates centred at $O_n$ and with the nonlinear terms cut off outside a small
ball; near an equilibrium the local stable and unstable manifolds of the flow are those of
its time-one map. Let\/ $\mathsf S$ be a hypersurface through $a_0$ which is transversal to
$X(a_0)$. The flows converge in $C^1$ on bounded intervals of time, so the traces
$\mathsf w^u_n$, $\mathsf w^s_n$ on\/ $\mathsf S$ near $a_0$ of the unstable and of the
stable manifold of $O_n$, transported from the local ones in the same bounded times as for
$X$, are submanifolds of dimension $N-1$ which converge in $C^1$ to the traces
$\mathsf w^u,\mathsf w^s$ of the manifolds of $O$. They lie in the sets
$\mathsf S_n=\mathsf S\cap\{\mathsf h_n=\mathsf h_n(O_n)\}$. Since $d\mathsf h(a_0)\ne0$
and $d\mathsf h(X)=0$, the restriction of $d\mathsf h$ to the tangent space of\/
$\mathsf S$ at $a_0$ is not zero; hence near $a_0$ the sets\/ $\mathsf S_n$ are
hypersurfaces of\/ $\mathsf S$, of dimension $2N-2$, which converge in $C^1$ to the
hypersurface $\mathsf S_\infty$ defined by $\mathsf h$. By \eqref{eq:loop-transverse} the
tangent spaces of\/ $\mathsf w^u$ and\/ $\mathsf w^s$ at $a_0$ have a trivial intersection,
and the sum of their dimensions is $2N-2$: the two traces intersect transversally in
$\mathsf S_\infty$ at $a_0$. Therefore there is a neighbourhood of $a_0$ in which for large
$n$ the traces $\mathsf w^u_n$ and $\mathsf w^s_n$ have exactly one common point $a_n$; the
intersection is transversal in $\mathsf S_n$, and $a_n\to a_0$. The orbit of $a_n$ is the
required loop. If the field depends on a parameter, we apply this to the sequences of the
values of the parameter which tend to a given one; by the uniqueness, the common point of the
traces depends continuously on the parameter.
\end{proof}

\begin{lemma}[products of pendulums]\label{lem:pendulum-product}
Let $m_i>0$, $a_i>0$ and $\hat s_i=\pm1$, $i=1,\dots,N$. The Hamiltonian field of the
function
\[
 \sum_{i=1}^N\hat s_i\,\bigl(\tfrac12\,m_i\,p_i^2+a_i\cos(2\pi z_i)\bigr)
\]
on $\T^N\times\R^N$ has a hyperbolic equilibrium at the origin, with the exponents
$\pm2\pi\sqrt{m_ia_i}$. For every $i_0$ the orbit on which the pair $(z_{i_0},p_{i_0})$
moves along a separatrix of its pendulum and the other pairs are at the origin is a
homoclinic loop, transverse in the level.
\end{lemma}

\begin{proof}
The system is a product. The stable and the unstable manifold of the origin are the
products of the separatrices of the pendulums. At a point of the loop the tangent spaces of
the two separatrices of the pair $i_0$ coincide with the line of the field, and for the
other pairs the stable and the unstable direction at the saddle are different. Hence the
two tangent spaces have only the line of the field in common. The differential of the
function at a point of the loop is that of the pendulum of the pair $i_0$ at a point which
is not its equilibrium, so it does not vanish.
\end{proof}

\subsection{Fast and slow pairs}\label{ss:wall-fast-slow}
The limit fields degenerate in two ways: one of the pairs becomes much slower, or much
faster, than the others. Both cases are covered by the following statement. Let
$N_f,N_s\ge1$, $N=N_f+N_s$, let $(x,P)\in\T^{N_f}\times\R^{N_f}$ be the \emph{fast} pairs
and $(y,J)\in\T^{N_s}\times\R^{N_s}$ the \emph{slow} ones; in this subsection these letters
have no other meaning. Consider the function
\begin{equation}\label{eq:fast-slow}
 \mathcal K=\tfrac12\,P\cdot\mathsf FP+\tfrac12\,J\cdot\mathsf SJ+U_f(x)
 +U_s\bigl(y+\mathsf C^tx\bigr)
\end{equation}
and the symplectic form $dP\wedge dx+\alpha^{-1}\,dJ\wedge dy$, where $\alpha>0$,
$\mathsf F$ and\/ $\mathsf S$ are symmetric matrices, $\mathsf C$ is a matrix with $N_f$
rows and $N_s$ columns, and
\[
 U_f(x)=\sum_{i\le N_f}\hat s_i\,a_i\cos(2\pi x_i),\qquad
 U_s(y)=\sum_{j\le N_s}\hat s_j'\,a_j'\cos(2\pi y_j),\qquad a_i,a_j'>0 .
\]
The equations of motion are
\begin{equation}\label{eq:fast-slow-system}
 \dot x=\mathsf FP,\qquad\dot P=-\partial_xU_f(x)-\mathsf C\,\partial U_s(y+\mathsf C^tx),
 \qquad\dot y=\alpha\,\mathsf SJ,\qquad\dot J=-\alpha\,\partial U_s(y+\mathsf C^tx).
\end{equation}
Here the argument of $U_s$ is defined on the lift of the fast angles near $x=0$; the
statement concerns a neighbourhood of the set $\{x=0,\ P=0\}$.

\begin{lemma}[fast and slow pairs]\label{lem:fast-slow}
Let $m_i,m_j'>0$, and let the amplitudes $a_i,a_j'$ range in a compact subset of
$(0,\infty)$. There is $\epsilon_0>0$ such that if
\[
 \|\mathsf F-\diag(\hat s_im_i)\|+\|\mathsf S-\diag(\hat s_j'm_j')\|+\|\mathsf C\|+\alpha
 <\epsilon_0 ,
\]
then the origin is a hyperbolic equilibrium of \eqref{eq:fast-slow-system} with stable and
unstable manifolds of dimension $N$, and it has a homoclinic loop which is transverse in
the level and on which $x$ and $P$ are small with $\epsilon_0$.
\end{lemma}

\begin{proof}
\emph{The invariant graph.} The origin is an equilibrium. We write the equations for
$(x,P)$ as the linear system $\dot x=\diag(\hat s_im_i)P$,
$\dot P=4\pi^2\diag(\hat s_ia_i)\,x$, which is hyperbolic with the exponents
$\pm2\pi\sqrt{m_ia_i}$, plus a remainder. The remainder consists of the terms
$(\mathsf F-\diag(\hat s_im_i))P$, of the nonlinear part of $\partial_xU_f$ and of the term
with\/ $\mathsf C$. We multiply the first two by a cut-off function which is equal to one in
a small ball of the variables $(x,P)$ and vanishes outside the ball of the double radius,
and in the equations for $(y,J)$ we replace $J$ by a bounded function of $J$ which coincides
with $J$ on a large ball; the radius of this ball is chosen so that it contains the
separatrices of the pendulums of the slow pairs with a margin. The modified system has the
form \eqref{eq:nh-system}: the central variables are $(y,J)$, and the hyperbolic variables
are linear combinations of $(x,P)$. The radius of the small ball is fixed first. The
derivative of the function $R$ of the modified system is small with $\epsilon_0$ and with
this radius, its derivatives of higher orders are bounded, and for $x=0$, $P=0$ its
hyperbolic components reduce to the term with\/ $\mathsf C$, which does not exceed
$c\,\|\mathsf C\|$. By Theorem~\ref{thm:graph} with $k=2$ the modified system has an
invariant graph $(x,P)=\mathsf z(y,J)$ of class $C^2$ with
\begin{equation}\label{eq:fast-slow-graph}
 |\mathsf z|\le c\,\|\mathsf C\|,\qquad\|D\mathsf z\|+\|D^2\mathsf z\|\le c ,
\end{equation}
where the constant $c$ does not depend on $\epsilon_0$. The graph contains the origin, which
is a bounded orbit.

\emph{The inner system.} On the graph, in the region where the system is not modified, after
the division of the field by $\alpha$ we have
$\dot y=\mathsf SJ$, $\dot J=-\partial U_s(y+\mathsf C^t\mathsf z_x(y,J))$, where
$\mathsf z_x$ is the component $x$ of\/ $\mathsf z$. By \eqref{eq:fast-slow-graph} the
function $\mathsf C^t\mathsf z_x$ is small in $C^1$ with\/ $\|\mathsf C\|$. Hence this
field is close in $C^1$ to the field of the product of pendulums
$\frac12J\cdot\diag(\hat s_j'm_j')J+U_s(y)$, and the restriction of $\mathcal K$ to the
graph, which is a first integral of it, is close to this function in $C^1$, up to a
constant: the difference consists of the terms
$\frac12\mathsf z_P\cdot\mathsf F\mathsf z_P$, $U_f(\mathsf z_x)-U_f(0)$,
$U_s(y+\mathsf C^t\mathsf z_x)-U_s(y)$ and
$\frac12J\cdot(\mathsf S-\diag(\hat s_j'm_j'))J$, each of which is small in $C^1$ on the
bounded sets. By Lemmas~\ref{lem:pendulum-product} and~\ref{lem:loop-persist}, for small
$\epsilon_0$ the inner field has a hyperbolic equilibrium, which is the origin, and a
homoclinic loop $\Gamma$ of it, transverse in the level inside the graph and close to the
loop of the first slow pair. This loop lies in the region where the system is not modified.

\emph{The full system.} By Theorem~\ref{thm:fibres} the points of the graph have strong
unstable and strong stable fibres of dimension $N_f$, whose tangent spaces at the base are
close to the unstable and to the stable subspace of the linear system for $(x,P)$; together
with the tangent space of the graph they span the whole space. The orbits of the fibre of a
point approach the orbit of this point in the corresponding direction of time. Hence the
union of the strong unstable fibres of the points of the inner unstable manifold of the
origin consists of orbits which tend to the origin in the past; it is a manifold of
dimension $N_s+N_f=N$, and so is the analogous union for the stable manifolds. The
linearization at the origin has the tangent space of the graph as an invariant subspace, on
which its eigenvalues are those of the inner system, of order $\alpha$ and off the imaginary
axis; the remaining eigenvalues are close to $\pm2\pi\sqrt{m_ia_i}$. Thus the origin is
hyperbolic, and the two unions are parts of its unstable and stable manifolds. At a point of\/
$\Gamma$ their tangent spaces are the sums of the tangent spaces of the inner manifolds and
of the tangent spaces of the fibres. By Lemma~\ref{lem:complementary} their intersection is
the intersection of the tangent spaces of the inner manifolds, that is, the line of the
field. The fibres which are used here are those of points of\/ $\Gamma$ and of orbits close
to it; they lie in the region where the system is not modified if only their parts close to
the base are taken.

\emph{Uniformity in the amplitudes.} The amplitudes enter only through the linear system for
$(x,P)$ and through the functions $U_f$ and $U_s$, and they enter continuously. Hence the
constants in the hypotheses of Theorems~\ref{thm:graph} and~\ref{thm:fibres}, the radii of
the cut-offs and the constant $c$ of \eqref{eq:fast-slow-graph} can be taken uniform on the
compact set of the amplitudes. The step in which Lemmas~\ref{lem:pendulum-product}
and~\ref{lem:loop-persist} are applied is made uniform by contradiction: if it failed for a
sequence of data with $\epsilon_0\to0$, we could pass to a subsequence along which the
amplitudes converge; along it the inner fields and their first integrals converge in $C^1$
on the bounded sets to those of the product of pendulums with the limit amplitudes, and
Lemma~\ref{lem:loop-persist}, applied to this sequence, gives the loop for all large
indices.
\end{proof}

\subsection{The limit fields}\label{ss:wall-field}
After the shift of the angles by the selected equilibrium \eqref{eq:wall-selected} and the
division by $T(e)$, the function \eqref{eq:wall-limit-H} takes the form
\begin{equation}\label{eq:wall-field}
 \mathcal K_\rho(z,p)=\tfrac d2\,p\cdot\mathsf M\,p+\sum_{i=1}^l\hat s_i\,a_i\cos(2\pi z_i),
 \qquad\mathsf M=G+\rho\,\mathsf u\otimes\mathsf u ,
\end{equation}
where $\mathsf u=(1,\mathsf u_\perp)$, $a_i\in[\frac12w_i,w_i]$, and
\begin{equation}\label{eq:wall-hat-s}
 \hat s_1=s_1\sign\bigl(1+\rho\,\mathsf u\cdot G^{-1}\mathsf u\bigr),\qquad
 \hat s_i=s_i\quad(i\ge2).
\end{equation}
Indeed, $\mathcal E_0'=1+\mathsf k\,\Theta=1+\rho\,\mathsf u\cdot G^{-1}\mathsf u$ by
\eqref{eq:wall-M}. The factor $d$ is removed by a change of the scale of $p$ and of the
time. We call a number $\rho>0$ \emph{regular} if
$1+\rho\,\mathsf u\cdot G^{-1}\mathsf u\ne0$, that is, if\/ $\mathsf M$ is nondegenerate.

\begin{proposition}[the limit fields]\label{prop:wall-field}
Let $l\ge2$, a vector of signs $s$ with $s_1=1$ unless all the signs are $-1$, and
$\kappa\in(0,1]$ be given. There is $\tau_{\mathrm f}>0$, depending only on $l$, $s$ and
$\kappa$, such
that the following holds for every symmetric matrix $G$ and every vector
$\mathsf u=(1,\mathsf u_\perp)$ with
\[
 \|G-\diag(s)\|+|\mathsf u_\perp|<\tau_{\mathrm f} ,
\]
for all amplitudes $a_i\in[\frac12w_i,w_i]$ and for every regular $\rho>0$: the origin is a
hyperbolic equilibrium of the Hamiltonian field of the function \eqref{eq:wall-field} with
the signs \eqref{eq:wall-hat-s}, and it has a homoclinic loop which is transverse in the
level.
\end{proposition}

No bound from below for the exponents of the equilibrium, uniform in $\rho$, is claimed, and
the exponents need not be real.

\begin{proof}
We may assume $d=1$. Suppose that the assertion is false. Then there are sequences
$G_n\to\diag(s)$, $\mathsf u_n\to(1,0,\dots,0)$, $a^{(n)}\to a$ and regular numbers $\rho_n$ for
which it fails; passing to a subsequence we may assume that $\rho_n$ tends to a limit
$\rho_\infty\in[0,\infty]$ and that the signs \eqref{eq:wall-hat-s} do not depend on $n$.
We write $\mathsf M_n=G_n+\rho_n\mathsf u_n\otimes\mathsf u_n$ and omit the index $n$ when
this is not ambiguous. There are three cases.

\emph{Case 1:} $\rho_\infty<\infty$ and $s_1+\rho_\infty\ne0$. Then\/ $\mathsf M_n$ tends
to the matrix $\diag(s_1+\rho_\infty,s_2,\dots,s_l)$, whose entries have the signs
$\hat s_i$, because $1+\rho\,\mathsf u\cdot G^{-1}\mathsf u\to1+s_1\rho_\infty$. The
functions $\mathcal K_{\rho_n}$ converge with all the derivatives, on the compact sets, to
a function of Lemma~\ref{lem:pendulum-product}. By this lemma and
Lemma~\ref{lem:loop-persist} the assertion holds for large $n$, a contradiction.

\emph{Case 2:} $\rho_\infty<\infty$ and $s_1+\rho_\infty=0$. Then all the signs are $-1$
and $\rho_\infty=1$. The block\/ $\mathsf M_{\perp\perp}$ tends to $-1$, and
$\mathsf M_{\perp1}=G_{\perp1}+\rho\,\mathsf u_\perp\to0$. Let
\[
 \mathsf F=\mathsf M_{\perp\perp},\qquad\mathsf c=\mathsf F^{-1}\mathsf M_{\perp1},\qquad
 \mathsf m=\mathsf M_{11}-\mathsf M_{1\perp}\mathsf F^{-1}\mathsf M_{\perp1} .
\]
The Schur complement\/ $\mathsf m$ tends to zero, it does not vanish because $\rho_n$ is
regular, and its sign is that of
$\det\mathsf M/\det\mathsf F$; since $\det\mathsf M=\det G\cdot(1+\rho\,\mathsf u\cdot
G^{-1}\mathsf u)$, where the signs of $\det G$ and $\det\mathsf F$ are $(-1)^l$ and
$(-1)^{l-1}$, this sign is $\hat s_1$. We put $\alpha=\sqrt{|\mathsf m|}$. Then
\[
 \tfrac12\,p\cdot\mathsf Mp=\tfrac12\,(p_\perp+p_1\mathsf c)\cdot\mathsf F\,
 (p_\perp+p_1\mathsf c)+\tfrac12\,\hat s_1\alpha^2p_1^2 .
\]
On a lift of the angles $z_\perp$ near the origin we introduce the variables
\[
 x=z_\perp,\qquad P=p_\perp+p_1\mathsf c,\qquad y=z_1-\mathsf c\cdot z_\perp,\qquad
 J=\alpha\,p_1;\qquad p\cdot dz=P\cdot dx+\alpha^{-1}J\,dy .
\]
In these variables the function \eqref{eq:wall-field} is of the form \eqref{eq:fast-slow}
with $N_f=l-1$, $N_s=1$, with the matrix\/ $\mathsf F\to\diag(\hat s_i)_{i\ge2}$, the number
$\mathsf S=\hat s_1$, the row\/ $\mathsf C^t=\mathsf c^t\to0$, and with $\alpha\to0$; the
fast harmonics are those with $i\ge2$ and the slow one is the first. By
Lemma~\ref{lem:fast-slow} the assertion holds for large $n$, a contradiction.

\emph{Case 3:} $\rho_\infty=\infty$. Then
$1+\rho\,\mathsf u\cdot G^{-1}\mathsf u$ has the sign $s_1$ for large $n$, so
$\hat s_1=1$. Let\/ $\mathsf L=\mathsf M_{11}=G_{11}+\rho\to+\infty$. Replacing $p$ by
$p/\sqrt{\mathsf L}$, which changes the field by a constant factor, we replace\/
$\mathsf M$ by $\mathsf M/\mathsf L$. Let
\[
 \mathsf c=\frac{\mathsf M_{\perp1}}{\mathsf L}
 =\frac{G_{\perp1}+\rho\,\mathsf u_\perp}{\mathsf L}\longrightarrow0,\qquad
 \alpha=\frac1{\sqrt{\mathsf L}},\qquad
 \mathsf S=\mathsf M_{\perp\perp}-\frac{\mathsf M_{\perp1}\otimes\mathsf M_{\perp1}}{\mathsf L} .
\]
A direct computation gives
\[
 \mathsf S=G_{\perp\perp}-\frac{G_{\perp1}\otimes G_{\perp1}}{\mathsf L}
 +\frac{\rho}{\mathsf L}\,\bigl(G_{11}\,\mathsf u_\perp\otimes\mathsf u_\perp
 -G_{\perp1}\otimes\mathsf u_\perp-\mathsf u_\perp\otimes G_{\perp1}\bigr):
\]
the term $\rho\,\mathsf u_\perp\otimes\mathsf u_\perp$, which need not be small, has
cancelled. Hence $\mathsf S\to\diag(s_i)_{i\ge2}$. After the change of the scale,
\[
 \tfrac12\,p\cdot\frac{\mathsf M}{\mathsf L}\,p=\tfrac12\,(p_1+\mathsf c\cdot p_\perp)^2
 +\tfrac12\,\alpha^2\,p_\perp\cdot\mathsf Sp_\perp ,
\]
and with $x=z_1$, $P=p_1+\mathsf c\cdot p_\perp$, $y=z_\perp-z_1\mathsf c$,
$J=\alpha\,p_\perp$ we have $p\cdot dz=P\,dx+\alpha^{-1}J\cdot dy$ and a function of the form
\eqref{eq:fast-slow} with $N_f=1$, $N_s=l-1$, $\mathsf F=1=\hat s_1$,
$\mathsf S\to\diag(\hat s_i)_{i\ge2}$, $\mathsf C=\mathsf c^t\to0$ and $\alpha\to0$. The
amplitude $a_1\ge\frac12\kappa^2$ of the fast harmonic is bounded away from zero. Again
Lemma~\ref{lem:fast-slow} gives a contradiction.

In the cases 2 and 3 both groups of pairs are not empty because $l\ge2$. The convention
on $s_1$ was used only to shorten the description of Case~2, whose algebra is the same for
every vector of signs with $s_1=-1$; the convention is essential in
Lemma~\ref{lem:wall-branch}(c) and in Section~\ref{sec:wall-minimum}, where $D$ must be
negative definite.
\end{proof}

\subsection{Hyperbolicity and windows}\label{ss:wall-windows}
From now on we assume that the tolerance of the model satisfies
\begin{equation}\label{eq:wall-tolerance-1}
 \tau_w\le\min\bigl\{\tfrac1{10}\,b_-^2,\ \tfrac12\,b_-\tau_{\mathrm f}\bigr\} ,
\end{equation}
where $\tau_{\mathrm f}$ is the number of Proposition~\ref{prop:wall-field}. Then
$|\mathsf u_\perp|=|b_\perp|/b_1<\tau_w/b_-$, and the proposition applies to all the limit
fields of the model.

\begin{proposition}[windows of the regular rotations]\label{prop:wall-windows}
In the situation of Proposition~\textup{\ref{prop:wall-regular}}, after decreasing $\eta_1$
and $\psi_1$, for $e\in\mathsf K_e$, $0<\eta\le\eta_1$ and\/ $\Psi=\eta\Psi_1$ as there:
\begin{enumerate}[label=\textup{(\alph*)},leftmargin=*]
\item the cycle $\gamma^\sigma(e)$ is hyperbolic in its level;
\item the fixed point $(z_c,0)$ of the map \eqref{eq:wall-regular-step} has discs
$\mathcal W^u$, $\mathcal W^s$ and a canonical window, which does not depend on $e$ in a
neighbourhood of every point of\/ $\mathsf K_e$, with the properties
\textup{(b)}--\textup{(e)} of Proposition~\textup{\ref{prop:window}}: the function $g$ is
defined, it has a zero, and it has a simple zero unless \eqref{eq:M} holds at some point of
the window. The function $g$ is of class $C^3$ in the abscissa $\mathsf q$, in $e$ and in
the coefficients of\/ $\Psi_1$;
\item a simple zero of $g$ is a point of a homoclinic orbit of $\gamma^\sigma(e)$ which is
transverse in the level; at a zero with $g'=0$ the traces of the stable and of the unstable
manifold of the cycle on the section have exactly one common tangent line.
\end{enumerate}
\end{proposition}

\begin{proof}
For $e\in\mathsf K_e$ the number $\rho(e)$ is regular, because $\mathcal E_0'(e)\ne0$. By
Proposition~\ref{prop:wall-field} the field $X_e$ of \eqref{eq:wall-regular-step}, which
after the shift of the angles and a change of the scales is the field of
\eqref{eq:wall-field}, has a hyperbolic equilibrium at the point $(z_0(e),0)$ and a
homoclinic loop transverse in the level. By Lemma~\ref{lem:loop-persist} the loop, and a
point $a_0$ on it, can be chosen continuously in $e$ near every point of the compact set\/
$\mathsf K_e$. Discs as in \ref{X3disc} exist for every $e$, of the form described after
\ref{X3disc}; the field depends analytically on $e$, so near every point of\/ $\mathsf K_e$
they can be taken with the same time $T$ and the same radius, and by the compactness of\/
$\mathsf K_e$ they all lie in one bounded open set $\mathcal A$. The maps
\eqref{eq:wall-regular-step} are exact with a primitive which is a function on the
cylinder, and they satisfy \ref{X2} on $\mathcal A$ with the step $\varsigma=\sqrt\eta$,
uniformly in $e$ and in $\Psi_1$ as $\eta\to0$, $\psi_1\to0$, because the remainder in
\eqref{eq:wall-regular-step} is bounded on the compact sets. Proposition~\ref{prop:window}
and Remark~\ref{rem:window} give (b) and (c) for the return map; the hyperbolicity of the
fixed point is the hyperbolicity of the cycle in its level, and a transversal intersection
of the discs on the section of the level is a transversal intersection of the manifolds of
the cycle in the level.
\end{proof}

\subsection{The far end}\label{ss:wall-far}
We use the rescaling of Section~\ref{ss:active-far}: $I=\sqrt e\,\mathsf i$,
$J=\sqrt e\,\mathsf j$, $\mathsf R=1/e$, $\mathsf s=\eta/e$; the rescaled Hamiltonian is the
model with the potential\/ $\mathsf RV$ and the strength\/ $\mathsf s$, and
$T_{\mathsf R}$, $\Theta_{\mathsf R}$ are the functions $T$, $\Theta$ for the potential\/
$\mathsf RV$, analytic up to\/ $\mathsf R=0$, where $T_0(\varepsilon)=(2A\varepsilon)^{-1/2}$
and $\Theta_0=A$. The rotation with the label $e$ corresponds to the rescaled momentum and
level
\[
 \mathsf j_0(\mathsf R)=-\frac{\sigma}{T_{\mathsf R}(1)}\,D^{-1}b,\qquad
 \mathcal E_{\mathsf R}=1+\tfrac12\,\mathsf j_0\cdot D\mathsf j_0 .
\]

\begin{proposition}[the far end]\label{prop:wall-far}
Let $e_1'>e_*$. There are $\mathsf s_1>0$, $\psi_1>0$ and $c_1$ such that the following holds
for $0\le\mathsf R\le1/e_1'$, $0<\mathsf s\le\mathsf s_1$ and for\/ $\Psi=\eta\Psi_1$ with a
spectrum in a given finite set and with the coefficients of\/ $\Psi_1$ at most $\psi_1$.
\begin{enumerate}[label=\textup{(\alph*)},leftmargin=*]
\item The return map of the rescaled system on the level $\mathcal E_{\mathsf R}$ has a fixed
point $(z_c,\mathsf j_c)$, analytic in $(\mathsf R,\mathsf s)$ up to\/ $\mathsf R=0$ and\/
$\mathsf s=0$ and in the coefficients of\/ $\Psi_1$, with
$\mathsf j_c=\mathsf j_0(\mathsf R)$ at\/ $\mathsf s=0$ and with $z_c=z_s$ at\/
$\mathsf R=\mathsf s=0$, $\Psi_1=0$. For\/ $\mathsf R=1/e>0$, $\mathsf s=\eta/e$ it is the
cycle $\gamma^\sigma(e)$ of Proposition~\textup{\ref{prop:wall-regular}}. The conclusions of
Proposition~\textup{\ref{prop:wall-windows}} hold for it, with\/ $\mathsf s$ in the role of
$\eta$.
\item The period of $\gamma^\sigma(e)$ is $e^{-1/2}\,\mathsf B(1/e,\eta/e)$ with an analytic
positive function\/ $\mathsf B$, and there is $e_2$ such that for $e\ge e_2$ and
$\eta\le\mathsf s_1e_1'$ the period decreases along the family, so that
$d\mathcal T/d\mathcal E<0$.
\item On $\gamma^\sigma(e)$, as functions of $x$ with one derivative,
\[
 |z-z_c|\le\frac{c_1}{e},\qquad
 \Bigl|\frac{I}{\sqrt e}-\sigma\sqrt{\tfrac2A}\,(1+A\mathsf k)\Bigr|
 +\Bigl|\frac{J}{\sqrt e}+\frac{I}{\sqrt e}\,\beta\Bigr|\le c_1\,\frac{1+\eta}{e} ,
\]
where $\beta$ is the vector of \eqref{eq:wall-far-end}, and\/
$|z_c-z_s|\le c_1(1/e+\psi_1)$.
\end{enumerate}
\end{proposition}

\begin{proof}
The proof of Proposition~\ref{prop:far} applies with the following changes. The derivative
of the vector \eqref{eq:wall-varpi} of the rescaled system with respect to\/ $\mathsf j$ at
the point $(\mathcal E_{\mathsf R},\mathsf j_0)$ is
$T_{\mathsf R}(1)\,(D+\Theta_{\mathsf R}(1)\,b\otimes b)$, whose determinant is
$T_{\mathsf R}(1)^l\det D\cdot(1+\mathsf k\,\Theta_{\mathsf R}(1))$. For\/
$\mathsf R=1/e>0$ the last factor is $\mathcal E_0'(e)\ne0$, because $e>e_*$, and for\/
$\mathsf R=0$ it is $1+A\mathsf k>\frac12$ by Lemma~\ref{lem:wall-k}. For\/ $\mathsf R=0$
the turn of the pendulum is uniform, the mean potential is $Z$, and all the values of the
parameter $\rho$ which occur are regular; on the outer part of the branch $\hat s=s$, so
the selected equilibrium at\/ $\mathsf R=0$ is $z_s$. Proposition~\ref{prop:wall-field}
holds for the limit fields up to\/ $\mathsf R=0$, and the proofs of
Propositions~\ref{prop:wall-regular} and~\ref{prop:wall-windows} apply on the compact set
$[0,1/e_1']$ of the parameter\/ $\mathsf R$. In particular, as in the proof of
Proposition~\ref{prop:far}(a), Lemma~\ref{lem:wall-return} holds for the rescaled system,
with\/ $\mathsf s$ in place of $\eta$, uniformly for $0\le\mathsf R\le1/e_1'$. This gives (a), and (b) is proved as in
Proposition~\ref{prop:far}(b), since $\mathcal E_0$ increases for $e>e_*$.

(c) For\/ $\mathsf R=0$, $\Psi=0$ and every\/ $\mathsf s$ the rescaled system does not
depend on $x$, and on a level close to $\mathcal E_0$ it has the cycle on which $z=z_s$,
the momentum\/ $\mathsf j$ is constant, $\dot z=\dot x\,b+D\mathsf j=0$, and
$A(\mathsf i+b\cdot\mathsf j)=\dot x=\sigma\sqrt{2A}$ up to $O(\mathsf s)$. For\/
$\mathsf s=0$ this gives $\mathsf j=-\sigma\sqrt{2A}\,D^{-1}b$ and
\[
 \mathsf i=\sigma\sqrt{\tfrac2A}-b\cdot\mathsf j=\sigma\sqrt{\tfrac2A}\,(1+A\mathsf k),
 \qquad\mathsf j=-\mathsf i\,\beta ,
\]
because $(D+A\,b\otimes b)^{-1}b=D^{-1}b/(1+A\mathsf k)$. The cycle of (a) depends
analytically on $(\mathsf R,\mathsf s)$ and on the coefficients of\/ $\Psi_1$ as a curve,
and for\/ $\mathsf R=0$ the terms with\/ $\Psi_1$ have the factor\/ $\mathsf s$; this gives
the estimates as in Proposition~\ref{prop:far}(c).
\end{proof}

\subsection{Summary}\label{ss:wall-regular-summary}
Let $e_\flat>0$ be a mark, with $e_\flat<e_*$ if all the signs are $-1$, and in this case
let $\epsilon_*>0$ be a number less than $e_*-e_\flat$.

\begin{proposition}[the rotations far from the saddle and from the turn]
\label{prop:wall-rotations}
Let the tolerance satisfy \eqref{eq:wall-tolerance-1}. There are $\eta_1>0$ and $\psi_1>0$,
depending on the data of the model, on $e_\flat$, $\epsilon_*$ and on a given finite set,
and a number $e_1>e_\flat$, depending on the data and on $e_\flat$, such that for
$0<\eta\le\eta_1$,
every $e_{\mathrm{cut}}\ge e_1$ and every correction\/ $\Psi=\eta\Psi_1$ with a spectrum in
the given set and with the coefficients of\/ $\Psi_1$ at most $\psi_1$ the following holds
for $\sigma=\pm1$.
\begin{enumerate}[label=\textup{(\alph*)},leftmargin=*]
\item The cycles $\gamma^\sigma(e)$ with $e_\flat\le e\le e_{\mathrm{cut}}$ and, if all the
signs are $-1$, with\/ $|e-e_*|\ge\epsilon_*$, are simple, have the winding $(\sigma,0)$,
are hyperbolic in their levels, depend analytically on $e$, and on each of the intervals of
$e$ they form a family which is parametrized by the level and has a twist.
\item Each of these cycles has a canonical window with a function $g$ as in
Proposition~\textup{\ref{prop:wall-windows}}, of class $C^3$ in the abscissa, the label $e$
and the coefficients of\/ $\Psi_1$; the windows are locally constant in $e$.
\item The cycle $\gamma^\sigma(e_{\mathrm{cut}})$ satisfies the estimates of
Proposition~\textup{\ref{prop:wall-far}(c)} with $e=e_{\mathrm{cut}}$ and with a constant
$c_1$ which depends on the data only.
\item On all these cycles, on the past half-orbits of the points of their unstable discs in
the windows and on the future half-orbits of the points of the stable discs,
$\sigma\dot x>0$.
\end{enumerate}
\end{proposition}

\begin{proof}
We take a number $e_1'>e_*$ in Proposition~\ref{prop:wall-far}, which gives $c_1$ and
$e_2$; increasing $e_2$, we may assume that $e_2\ge e_1'$. We put
$e_1=\max\{e_2,e_\flat+1\}$ and apply Propositions~\ref{prop:wall-regular}
and~\ref{prop:wall-windows} to the compact set of the values $e\in[e_\flat,e_2]$ with\/
$|e-e_*|\ge\epsilon_*$; the values $e\ge e_1'$ are covered by
Proposition~\ref{prop:wall-far} if $\eta_1\le\mathsf s_1e_1'$. On the overlaps the cycles
coincide by the uniqueness in Proposition~\ref{prop:wall-regular}(a). The twist is given by
Proposition~\ref{prop:wall-regular}(b) and by Proposition~\ref{prop:wall-far}(b). The last
assertion holds because the discs in the windows are obtained from the local ones by powers
of the return maps and of their inverses, which are defined on arcs of orbits with
$\sigma\dot x>0$.
\end{proof}

\section{The turning point of the wall model}\label{sec:wall-minimum}

In this section all the signs are negative, $s_1=\dots=s_l=-1$, so that by
Lemma~\ref{lem:wall-branch}(c) the branch \eqref{eq:wall-branch} has the turning point $e_*$.
We study the return map near the corresponding point of the branch. The section is the
analogue of Section~\ref{ss:active-turn} and has the same structure: an exact centring at
the turning point; a central zone, in which the level is $\mathcal E_*+\eta^{2/3}\ell$ and
the two cycles and the two connections between them are seen in one chart; and a
transitional zone, in which the cycles and their loops are followed up to the regular
rotations of Proposition~\ref{prop:wall-regular}. The new feature is that only one
direction of the momenta degenerates: $\partial_J\varpi$ has a one-dimensional kernel at the
turning point. The remaining $l-1$ junior pairs stay hyperbolic and move with the step
$\sqrt\eta$, while the degenerate direction moves with a smaller step. We eliminate the fast
pairs by an invariant graph whose distance from its limit is controlled by the ratio
$\theta$ of the two steps, not by its inverse. On the graph the return map is a map of an
annulus close to the identity, exact with respect to a suitable form, and the tools of
Section~\ref{sec:smallstep} for one degree of freedom apply to it.

\emph{Standing assumptions.} Throughout the section $s_i=-1$ for all $i$, the direction
$\sigma$ is fixed, $k=10$ is the order of smoothness which is used, and the tolerance
satisfies
\begin{equation}\label{eq:wm-tolerance}
 \tau_w\le\tfrac1{10}\,b_-^2,\qquad\tau_w\le\frac{10^{-3}\,b_-}{\sqrt{k+3}} .
\end{equation}
These conditions depend only on the tolerances; we keep the letter $k$ in the formulas to
show where the smoothness enters. Constants which depend only on the tolerances and on $l$
are called absolute, as in Section~\ref{ss:wall-model}; all the other constants and
thresholds may depend on the data $A,d,G,b,V$ and on the finite set\/ $\mathsf S$ which
contains the spectrum of the correction. The correction is $\Psi=\eta\Psi_1$, where
$\Psi_1$ has the spectrum in\/ $\mathsf S$ and coefficients at most $\psi_1$ in absolute
value. As in the proof of Proposition~\ref{prop:regular}, Lemma~\ref{lem:wall-return}(b)
then holds with functions $a_1,a_2,a_3$ which depend analytically also on the coefficients
of\/ $\Psi_1$, and the value of $a_2$ at $\eta=0$ is $-\partial_z\mathcal Z$ plus the
derivative in $z$ of the integral of\/ $-\Psi_1$ along the unperturbed turn; the latter is
bounded by $C\psi_1$ with all its derivatives.

\subsection{Exact centring}\label{ss:wm-centring}
We write $\mathcal E_*=\mathcal E_0(e_*)$, $T_*=T(e_*)$, $T_*'=T'(e_*)$,
$\Theta_*=\Theta(e_*)$ and $J_*=J_0(e_*)=(J_{*1},J_{*\perp})$. Since
$\mathcal E_0'(e_*)=1+\mathsf k\,\Theta_*=0$, we have $\Theta_*=1/|\mathsf k|$. By
Lemma~\ref{lem:wall-branch}(a) the matrix $\partial_J\varpi$ is symmetric, and at the point
$(\mathcal E_*,J_*)$ it is $T_*\mathsf M_*$, $\mathsf M_*=D+\Theta_*\,b\otimes b$.

\begin{lemma}[the kernel]\label{lem:wm-kernel}
\begin{enumerate}[label=\textup{(\alph*)},leftmargin=*]
\item The first component of $D^{-1}b$ is negative, and the kernel of\/ $\mathsf M_*$ is
spanned by the vector $(1,\mathsf v)=D^{-1}b/(D^{-1}b)_1$, where
$\mathsf v\in\R^{l-1}$ and $|\mathsf v|\le3\tau_w/b_-$.
\item The matrix\/ $\mathsf N=-T_*(\mathsf M_*)_{\perp\perp}$ is positive definite, and
$\mathsf N=T_*d\,(1+\mathsf E_{\mathsf N})$ with\/ $\|\mathsf E_{\mathsf N}\|\le2\tau_w$.
\end{enumerate}
\end{lemma}

\begin{proof}
(a) We have $D^{-1}b=G^{-1}b/d$. By Lemma~\ref{lem:wall-k} the first component of $G^{-1}b$
is negative and at least $\frac12b_-$ in absolute value. Further
$G^{-1}b=\diag(s)\,b+(G^{-1}-\diag(s))\,b$, where $|(\diag(s)b)_\perp|=|b_\perp|<\tau_w$ and
$\|G^{-1}-\diag(s)\|\,|b|\le2\tau_w\cdot\frac14$; hence
$|(G^{-1}b)_\perp|\le\frac32\tau_w$. The kernel is that of Lemma~\ref{lem:wall-branch}(c).

(b) We have $-(\mathsf M_*)_{\perp\perp}=d\,\bigl(-G_{\perp\perp}-(\Theta_*/d)\,b_\perp\otimes
b_\perp\bigr)$, where $\|-G_{\perp\perp}-1\|\le\|G-\diag(s)\|<\tau_w$ and, by
Lemma~\ref{lem:wall-k}, $\Theta_*/d=1/(d|\mathsf k|)\le2/b_-^2$, so that
$(\Theta_*/d)|b_\perp|^2\le2\tau_w^2/b_-^2\le\frac15\tau_w$ by \eqref{eq:wm-tolerance}.
\end{proof}

\begin{lemma}[reduction to one equation]\label{lem:wm-centring}
There are a neighbourhood\/ $\mathcal U$ of $(\mathcal E_*,J_{*1})$ and an analytic map
$\mathsf g:\mathcal U\to\R^{l-1}$ with $\mathsf g(\mathcal E_*,J_{*1})=J_{*\perp}$ such that
for $(\mathcal E,J)$ near $(\mathcal E_*,J_*)$ the equations $\varpi_\perp(\mathcal E,J)=0$
hold if and only if $J_\perp=\mathsf g(\mathcal E,J_1)$. Let
$\mathsf f(\mathcal E,J_1)=\varpi_1(\mathcal E,J_1,\mathsf g(\mathcal E,J_1))$. Then:
\begin{enumerate}[label=\textup{(\alph*)},leftmargin=*]
\item on\/ $\mathcal U$, at the points $J_\perp=\mathsf g(\mathcal E,J_1)$,
\begin{equation}\label{eq:wm-sym}
 \partial_{J_\perp}\varpi_1+(\partial_{J_1}\mathsf g)^{\mathsf T}\,
 \partial_{J_\perp}\varpi_\perp=0 ,
\end{equation}
$\partial_{J_1}\mathsf f$ is the Schur complement of the block $\partial_{J_\perp}\varpi_\perp$
in $\partial_J\varpi$, and $\partial_{J_1}\mathsf g=\mathsf v$ at
$(\mathcal E_*,J_{*1})$;
\item $\mathsf f=\partial_{J_1}\mathsf f=0$ at $(\mathcal E_*,J_{*1})$, and
\[
 a_*:=\partial_{\mathcal E}\mathsf f(\mathcal E_*,J_{*1})
 =-\frac{\sigma T_*'}{T_*}\,(1,\mathsf v)\cdot b\ne0,\qquad\sign a_*=\sigma ;
\]
\item $\partial_{J_1}^2\mathsf f(\mathcal E_*,J_{*1})=-2a_*c_*$, where
$c_*=\mathcal E_0''(e_*)/(2J_{0,1}'(e_*)^2)>0$ and $J_{0,1}$ is the first component of
$J_0$; moreover $\sign J_{0,1}'(e_*)=\sigma$;
\item on the branch near $e_*$, $\sign\partial_{J_1}\mathsf f=-\sign\mathcal E_0'(e)$.
\end{enumerate}
\end{lemma}

\begin{proof}
At $(\mathcal E_*,J_*)$ we have $\varpi=0$ and
$\partial_{J_\perp}\varpi_\perp=-\mathsf N$, which is invertible; the implicit function
theorem gives $\mathsf g$. (a) Differentiating $\varpi_\perp(\mathcal E,J_1,\mathsf g)=0$ in
$J_1$ we get $\partial_{J_1}\varpi_\perp+\partial_{J_\perp}\varpi_\perp\,\partial_{J_1}\mathsf
g=0$. By the symmetry of $\partial_J\varpi$, the column $\partial_{J_1}\varpi_\perp$ is the
transpose of the row $\partial_{J_\perp}\varpi_1$, and $\partial_{J_\perp}\varpi_\perp$ is
symmetric; transposing, we get \eqref{eq:wm-sym}. Then
$\partial_{J_1}\mathsf f=\partial_{J_1}\varpi_1+\partial_{J_\perp}\varpi_1\,\partial_{J_1}\mathsf
g=\partial_{J_1}\varpi_1-\partial_{J_\perp}\varpi_1(\partial_{J_\perp}\varpi_\perp)^{-1}
\partial_{J_1}\varpi_\perp$. At the centre, $\mathsf M_*(1,\mathsf v)=0$ gives
$(\mathsf M_*)_{\perp1}+(\mathsf M_*)_{\perp\perp}\mathsf v=0$, that is,
$\mathsf v=\partial_{J_1}\mathsf g$.

(b) $\mathsf f=0$ because the point lies on the branch, and $\partial_{J_1}\mathsf f$ is the
first component of $\partial_J\varpi\,(1,\mathsf v)=T_*\mathsf M_*(1,\mathsf v)=0$. Next,
$\partial_{\mathcal E}\mathsf f=\partial_{\mathcal E}\varpi_1+\partial_{J_\perp}\varpi_1\,
\partial_{\mathcal E}\mathsf g$ and $\partial_{\mathcal E}\mathsf
g=-(\partial_{J_\perp}\varpi_\perp)^{-1}\partial_{\mathcal E}\varpi_\perp$; by
\eqref{eq:wm-sym} at the centre the second term is $\mathsf v\cdot\partial_{\mathcal E}
\varpi_\perp$. Hence $a_*=(1,\mathsf v)\cdot\partial_{\mathcal E}\varpi$, and
$\partial_{\mathcal E}\varpi=-\sigma T_*'b/T_*$ by Lemma~\ref{lem:wall-branch}(a). Finally
$(1,\mathsf v)\cdot b=\mathsf k/(D^{-1}b)_1>0$, since $\mathsf k<0$ and $(D^{-1}b)_1<0$, and
$T_*'<0$.

(c) For $e$ near $e_*$ the point $(\mathcal E_0(e),J_0(e))$ satisfies $\varpi=0$, so
$\mathsf f(\mathcal E_0(e),J_{0,1}(e))=0$. Differentiating twice at $e_*$, where
$\mathcal E_0'=0$ and $\partial_{J_1}\mathsf f=0$, we get
$\partial_{J_1}^2\mathsf f\,(J_{0,1}')^2+a_*\mathcal E_0''=0$. Here
$J_{0,1}'=\sigma T'(D^{-1}b)_1/T^2$ has the sign $\sigma$, and $\mathcal E_0''(e_*)>0$ by
Lemma~\ref{lem:wall-branch}(c).

(d) By (a), $\det\partial_J\varpi=\det\partial_{J_\perp}\varpi_\perp\cdot\partial_{J_1}
\mathsf f$. Near the centre $\partial_{J_\perp}\varpi_\perp$ is negative definite, so its
determinant has the sign $(-1)^{l-1}$, while on the branch
$\det\partial_J\varpi=T^l\det D\cdot\mathcal E_0'$ has the sign $(-1)^l\sign\mathcal E_0'$.
\end{proof}

\begin{lemma}[exact roots]\label{lem:wm-roots}
There are $\tau_{\mathrm r}>0$ and analytic functions $\mathsf j_{\mathrm{in}}(\tau)$,
$\mathsf j_{\mathrm{out}}(\tau)$, $|\tau|<\tau_{\mathrm r}$, such that for
$0<\tau<\tau_{\mathrm r}$ the
solutions $J_1$ of\/ $\mathsf f(\mathcal E_*+\tau^2,J_1)=0$ near $J_{*1}$ are exactly
$\mathsf j_{\mathrm{in}}(\tau)$ and $\mathsf j_{\mathrm{out}}(\tau)$, and
\begin{equation}\label{eq:wm-roots}
 \mathsf j_{\mathrm{in}}(\tau)=J_{*1}-\frac{\sigma\tau}{\sqrt{c_*}}+O(\tau^2),\qquad
 \mathsf j_{\mathrm{out}}(\tau)=J_{*1}+\frac{\sigma\tau}{\sqrt{c_*}}+O(\tau^2).
\end{equation}
The functions $\mathsf k_\iota(\tau)=\partial_{J_1}\mathsf f(\mathcal E_*+\tau^2,
\mathsf j_\iota(\tau))/\tau$, $\iota\in\{\mathrm{in},\mathrm{out}\}$, are analytic, and
\[
 \mathsf k_{\mathrm{in}}(0)=2|a_*|\sqrt{c_*}>0,\qquad
 \mathsf k_{\mathrm{out}}(0)=-2|a_*|\sqrt{c_*}<0 .
\]
For $0<\tau<\tau_{\mathrm r}$ the points $(\mathcal E_*+\tau^2,\mathsf j_\iota(\tau),
\mathsf g(\mathcal E_*+\tau^2,\mathsf j_\iota(\tau)))$ are the two points of the branch on
this level: $\mathsf j_\iota(\tau)=J_{0,1}(e_\iota(\tau))$, where
$e_{\mathrm{in}}(\tau)<e_*<e_{\mathrm{out}}(\tau)$ are the two solutions of\/
$\mathcal E_0(e)=\mathcal E_*+\tau^2$.
\end{lemma}

\begin{proof}
By Lemma~\ref{lem:wm-centring}, $\mathsf f(\mathcal E_*+\tau^2,J_{*1}+\tau q)=\tau^2F(\tau,q)$
with an analytic function $F$, $F(0,q)=a_*(1-c_*q^2)$. The roots $q=\pm c_*^{-1/2}$ are
simple, and the implicit function theorem gives two analytic roots $q(\tau)$. Since
$\mathsf f(\mathcal E_*,J_1)$ has a zero of order exactly two at $J_{*1}$, by the
Weierstrass preparation theorem $\mathsf f(\mathcal E,\cdot)$ has exactly two zeros, counted
with multiplicity, near $J_{*1}$ for every $\mathcal E$ near $\mathcal E_*$; hence there are
no others. The derivative of $\mathsf f$ at the root $J_{*1}+\tau q(\tau)$ is
$\tau\,\partial_qF(\tau,q(\tau))$, and $\partial_qF(0,\pm c_*^{-1/2})=\mp2a_*\sqrt{c_*}$.
The two points of the branch on the level are roots, and they are different; by
Lemma~\ref{lem:wm-centring}(c) the root with $J_{0,1}-J_{*1}$ of the sign $\sigma$ belongs
to the outer part. We name the roots accordingly; then $\mathsf k_\iota$ have the stated
values, since $\sign a_*=\sigma$, in accordance with Lemma~\ref{lem:wm-centring}(d).
\end{proof}

The numbers $|\mathsf v|$ and\/ $\|\mathsf E_{\mathsf N}\|$ are bounded in terms of the
tolerances only; the numbers $\tau_{\mathrm r}$, $a_*$, $c_*$ and the neighbourhood\/
$\mathcal U$ depend on the data.

\subsection{The reduced potential}\label{ss:wm-potential}
By Lemma~\ref{lem:wall-return}(c),
$\bar Z_*:=\bar Z_{e_*}=\sum_i\mathsf a_i\cos(2\pi(z_i-\vartheta_{*i}))$, where
$\mathsf a_i=a_{e_*,i}$ and $\vartheta_{*i}=\vartheta_{e_*,i}$; thus
$\frac12\kappa^2\le\mathsf a_1\le\kappa^2$ and $\frac12\le\mathsf a_i\le1$ for $i\ge2$. We
shift the phases: $z_1=\vartheta_{*1}+\hat z_1$, $z_\perp=\vartheta_{*\perp}+\frac12+\mathsf
x$, with a vector $\mathsf x\in\R^{l-1}$ of lifted transverse angles; then
$\bar Z_*=\mathsf a_1\cos2\pi\hat z_1-\sum_{i\ge2}\mathsf a_i\cos2\pi\mathsf x_i$. For
$y\in\R$ and\/ $|\mathsf x|\le\frac18$ let
\begin{equation}\label{eq:wm-U}
 U(y,\mathsf x)=\mathsf a_1\cos\bigl(2\pi(y-\mathsf v\cdot\mathsf x)\bigr)
 -\sum_{i\ge2}\mathsf a_i\cos(2\pi\mathsf x_i),
\end{equation}
which is $\bar Z_*$ in the variables $(y,\mathsf x)$, $y=\hat z_1+\mathsf v\cdot\mathsf x$.

\begin{lemma}[the reduced potential]\label{lem:wm-potential}
Let\/ $|\mathsf v|\le\frac1{16}$; by Lemma~\textup{\ref{lem:wm-kernel}} and
\eqref{eq:wm-tolerance} this holds. Then:
\begin{enumerate}[label=\textup{(\alph*)},leftmargin=*]
\item On\/ $|\mathsf x|\le\frac18$ we have $\partial_{\mathsf x}^2U\ge\frac{4\pi^2}3$, and
for every $y$ the function $U(y,\cdot)$ has exactly one critical point $\mathsf x_0(y)$ in
this ball, its strict minimum. The function $\mathsf x_0$ is analytic and $1$-periodic,
$|\mathsf x_0|\le\frac12\mathsf a_1|\mathsf v|$, and $\|\mathsf x_0^{(j)}\|\le
C_j\mathsf a_1|\mathsf v|$ with absolute constants.
\item The function $U_0(y)=U(y,\mathsf x_0(y))$ has $U_0'(y)=\partial_yU(y,\mathsf x_0(y))$.
Its critical points are exactly the points of $\Z$ and of $\frac12+\Z$, where
$\mathsf x_0=0$; $y=0$ is a nondegenerate maximum and $y=\frac12$ a nondegenerate minimum,
$U_0$ is strictly monotone between them, and
\[
 U_0(0)-U_0(\tfrac12)=2\mathsf a_1 .
\]
\item $S(y):=\partial^2_{\mathsf x}U(y,\mathsf x_0(y))=4\pi^2\diag(\mathsf
a_2,\dots,\mathsf a_l)+\mathsf E_S(y)$ with\/ $\|\mathsf E_S(y)\|\le24\pi^2|\mathsf v|^2$.
\end{enumerate}
\end{lemma}

\begin{proof}
(a) We have $\partial_{\mathsf x_j}U=2\pi\mathsf a_1\mathsf v_j\sin(2\pi(y-\mathsf
v\cdot\mathsf x))+2\pi\mathsf a_j\sin2\pi\mathsf x_j$ and
\[
 \partial_{\mathsf x}^2U=4\pi^2\diag\bigl(\mathsf a_j\cos2\pi\mathsf x_j\bigr)
 -4\pi^2\mathsf a_1\cos\bigl(2\pi(y-\mathsf v\cdot\mathsf x)\bigr)\,\mathsf v\otimes\mathsf v .
\]
On the ball $\cos2\pi\mathsf x_j\ge\cos\frac\pi4$, so $\partial_{\mathsf x}^2U\ge
4\pi^2(\frac1{2\sqrt2}-|\mathsf v|^2)\ge\frac{4\pi^2}3$. At $\mathsf x=0$ the gradient is
at most $2\pi\mathsf a_1|\mathsf v|\le\frac\pi8$ in norm. By the strict convexity the
radial derivative of $U(y,\cdot)$ on the sphere $|\mathsf x|=\frac18$ is at least
$\frac18\cdot\frac{4\pi^2}3-\frac\pi8>0$, so the minimum on the ball is interior, it is the
only critical point there, and $|\mathsf x_0|\le\frac3{4\pi^2}\,2\pi\mathsf a_1|\mathsf v|
\le\frac12\mathsf a_1|\mathsf v|$. The implicit function theorem gives the analyticity, and
the periodicity follows from the uniqueness. Differentiating the identity
$\partial_{\mathsf x}U(y,\mathsf x_0(y))=0$ $j$ times, we express $\mathsf x_0^{(j)}$
through $(\partial_{\mathsf x}^2U)^{-1}$ and a sum of products of derivatives of $U$ with
lower derivatives of $\mathsf x_0$; every derivative of $U$ which contains $\partial_y$ and
$\partial_{\mathsf x}$ contains the factor $\mathsf a_1\mathsf v$, and each of the other
products contains a derivative $\mathsf x_0^{(i)}$, $1\le i<j$; by induction we get the
bounds.

(b) The formula for $U_0'$ holds because $\partial_{\mathsf x}U(y,\mathsf x_0)=0$. If
$U_0'(y)=-2\pi\mathsf a_1\sin(2\pi(y-\mathsf v\cdot\mathsf x_0))=0$, then the equation
$\partial_{\mathsf x}U(y,\mathsf x_0)=0$ gives $\sin2\pi\mathsf x_{0,j}=0$ for all $j$, hence
$\mathsf x_0=0$ since $|\mathsf x_0|\le\frac18$, and then $\sin2\pi y=0$. Conversely, for
$y\in\frac12\Z$ the point $\mathsf x=0$ is critical for $U(y,\cdot)$, so $\mathsf
x_0(y)=0$. At such a point $U_0''$ is the Schur complement of the block
$\partial_{\mathsf x}^2U>0$ in the Hessian of $U$. Since $U(y,\mathsf x)=\hat U(y-\mathsf
v\cdot\mathsf x,\mathsf x)$ with $\hat U(\hat z_1,\mathsf x)=\mathsf a_1\cos2\pi\hat
z_1-\sum\mathsf a_i\cos2\pi\mathsf x_i$, the Hessian of $U$ is congruent to that of $\hat U$,
which is $4\pi^2\diag(-\mathsf a_1,\mathsf a_2,\dots,\mathsf a_l)$ at $y=0$ and
$4\pi^2\diag(\mathsf a_1,\dots,\mathsf a_l)$ at $y=\frac12$. By the additivity of the
inertia for the Schur complement, $U_0''(0)<0<U_0''(\frac12)$. Since there are no other
critical points in a period, $U_0$ is strictly monotone between them, and the values are
$U_0(0)=\mathsf a_1-\sum_{i\ge2}\mathsf a_i$, $U_0(\frac12)=-\mathsf
a_1-\sum_{i\ge2}\mathsf a_i$.

(c) By (a), $\mathsf E_S(y)$ is the sum of the diagonal matrix with the entries
$4\pi^2\mathsf a_j(\cos2\pi\mathsf x_{0,j}-1)$ and of the rank-one term. Since
$|\mathsf x_0|\le\frac12|\mathsf v|$, we have $4\pi^2|\mathsf a_j(\cos2\pi\mathsf
x_{0,j}-1)|\le8\pi^4|\mathsf x_0|^2\le2\pi^4|\mathsf v|^2\le20\pi^2|\mathsf v|^2$, and the
rank-one term is at most $4\pi^2|\mathsf v|^2$.
\end{proof}

The condition on $\mathsf v$ does not depend on the profile $V$ nor on the position of
$e_*$; this is why the tolerance can be chosen before the data.

\subsection{Two rescalings of the return map}\label{ss:wm-scalings}
Let $u=\eta^{1/3}$, and let $0<\ell_-<\ell_0<\ell_+$, where
\begin{equation}\label{eq:wm-l0}
 \ell_0=\Bigl(\frac{3\sqrt{c_*}\,T_*\mathsf a_1}{2|a_*|}\Bigr)^{2/3} .
\end{equation}
On the section $\{x=0\}$ of a level $\mathcal E$ near $\mathcal E_*$ we use, for
$(\mathcal E,J_1)\in\mathcal U$, the coordinates $(y,\mathsf x,J_1,\mathsf p)$ defined by
\begin{equation}\label{eq:wm-coord}
 z_1=\vartheta_{*1}+y-\partial_{J_1}\mathsf g(\mathcal E,J_1)\cdot\mathsf x,\qquad
 z_\perp=\vartheta_{*\perp}+\tfrac12+\mathsf x,\qquad
 J_\perp=\mathsf g(\mathcal E,J_1)+\sqrt\eta\,\mathsf p ,
\end{equation}
with $y\in\R$ taken modulo one and\/ $|\mathsf x|\le\frac18$, and two scalings of $J_1$:
\begin{itemize}[leftmargin=*]
\item the \emph{transitional charts} $(\mathrm T_\iota)$, $\iota\in\{\mathrm{in},\mathrm{out}\}$:
$\mathcal E=\mathcal E_*+\tau^2$ with $u\sqrt{\ell_-}\le\tau\le\tau_1$, where
$\tau_1<\tau_{\mathrm r}$ is chosen below, and
\[
 J_1=\mathsf j_\iota(\tau)+\delta\,p,\qquad\mu=\sqrt{\eta/\tau^3},\qquad\delta=\tau\mu,
 \qquad\varsigma=\tau^2\mu=\sqrt{\eta\tau};
\]
\item the \emph{central chart} $(\mathrm C)$: $\mathcal E=\mathcal E_*+u^2\ell$ with
$\ell\in[\frac12\ell_-,2\ell_+]$, and
\[
 J_1=J_{*1}+\delta\,p,\qquad\delta=u,\qquad\varsigma=u^2 .
\]
\end{itemize}
In both cases $\varsigma=\eta/\delta$, and we put
\[
 \theta=\frac{\varsigma}{\sqrt\eta}=\frac{\sqrt\eta}{\delta},\qquad\theta_1=\theta+\psi_1;
\]
thus $\theta=\sqrt\tau$ in $(\mathrm T_\iota)$ and $\theta=\sqrt u$ in $(\mathrm C)$. In the
range of $(\mathrm T_\iota)$ we have $0<\mu\le\mu_+:=\ell_-^{-3/4}$, so $\delta\le\mu_+\tau$,
$\sqrt\eta\le\mu_+\tau^{3/2}$ and $\tau\mu^2\le\mu_+^2\tau$. The step of the variables
$(\mathsf x,\mathsf p)$ will be $\sqrt\eta$ and that of $(y,p)$ will be $\varsigma$. The charts
are shown in Figure~\ref{fig:turn-charts}.

\input{figures/fig-turn-charts}

\begin{lemma}[the form]\label{lem:wm-form}
On a fixed level, in the coordinates \eqref{eq:wm-coord},
\begin{equation}\label{eq:wm-form}
 J\cdot dz=J_1\,dy+d\bigl[(\mathsf g-J_1\,\partial_{J_1}\mathsf g)\cdot\mathsf x\bigr]
 +\sqrt\eta\,\mathsf p\cdot d\mathsf x .
\end{equation}
Consequently, in each chart $J\cdot dz=\delta\,(p\,dy+\theta\,\mathsf p\cdot d\mathsf x)
+\mathsf j\,dy+d\Phi$, where $\mathsf j=\mathsf j_\iota(\tau)$, respectively $J_{*1}$, is
constant on the level and\/ $\Phi=(\mathsf g-J_1\partial_{J_1}\mathsf g)\cdot\mathsf x$ is a
function on the chart.
\end{lemma}

\begin{proof}
$J\cdot dz=J_1\,d\hat z_1+J_\perp\cdot d\mathsf x$ with
$\hat z_1=y-\partial_{J_1}\mathsf g\cdot\mathsf x$. On the level, $\mathsf g$ and
$\partial_{J_1}\mathsf g$ are functions of $J_1$ alone, so
$d\mathsf g=\partial_{J_1}\mathsf g\,dJ_1$, and
$d[(\mathsf g-J_1\partial_{J_1}\mathsf g)\cdot\mathsf x]=(\mathsf g-J_1\partial_{J_1}\mathsf
g)\cdot d\mathsf x-J_1\,\mathsf x\cdot d(\partial_{J_1}\mathsf g)$, which is exactly the
difference of the two sides of \eqref{eq:wm-form} without the last term. The second
statement follows from $J_1=\mathsf j+\delta p$ and $\sqrt\eta=\theta\delta$.
\end{proof}

We fix a number $\mathsf r\ge1$ (it is chosen in Section~\ref{ss:wm-loops}) and the domain
$\mathcal D=\{y\in\R,\ |p|\le2\mathsf r,\ |\mathsf x|\le\frac18,\ |\mathsf p|\le1\}$.

\begin{lemma}[expansions]\label{lem:wm-expansions}
There are $\tau_1,\eta_1,\psi_1>0$ and $C$ such that for $0<\eta\le\eta_1$ the return map
$\mathcal P:(y,p,\mathsf x,\mathsf p)\mapsto(y',p',\mathsf x',\mathsf p')$ of the level is
defined on\/ $\mathcal D$ in each chart, commutes with $y\mapsto y+1$, and
\begin{equation}\label{eq:wm-step}
\begin{aligned}
 \mathsf x'&=\mathsf x+\sqrt\eta\,\bigl(-\mathsf N\mathsf p+\mathsf e_{\mathsf x}\bigr),&
 \mathsf p'&=\mathsf p+\sqrt\eta\,\bigl(-T_*\partial_{\mathsf x}U(y,\mathsf x)
 +\mathsf e_{\mathsf p}\bigr),\\
 y'&=y+\varsigma\,\bigl(F(p)+\mathsf e_y\bigr),&
 p'&=p+\varsigma\,\bigl(-T_*\partial_yU(y,\mathsf x)+\mathsf e_p\bigr),
\end{aligned}
\end{equation}
with $F(p)=\mathsf k_\iota(0)\,p-a_*c_*\mu\,p^2$ in $(\mathrm T_\iota)$ and
$F(p)=a_*(\ell-c_*p^2)$ in $(\mathrm C)$, where the remainders satisfy
\[
 \|(\mathsf e_{\mathsf x},\mathsf e_{\mathsf p},\mathsf e_y,\mathsf e_p)\|_{C^{k+2}(\mathcal D)}
 \le C\,(\theta^2+\psi_1),
\]
uniformly with respect to $\tau$ in the range of $(\mathrm T_\iota)$, respectively to
$\ell\in[\frac12\ell_-,2\ell_+]$; in $(\mathrm C)$ the norm includes the derivatives with
respect to $\ell$.
\end{lemma}

\begin{proof}
In both charts $|J-J_*|\le C\tau$ (with $\tau=u\sqrt\ell$ in $(\mathrm C)$) and
$\mathcal E-\frac12J\cdot DJ$ is close to $e_*>0$, so the map is defined and
Lemma~\ref{lem:wall-return}(b) applies: $z'=z+\varpi(\mathcal E,J)+\eta a_1$,
$J'=J+\eta a_2$. Since $\mathcal Z(z;\mathcal E_*,J_*)=T_*\bar Z_*(z)$, we have
$a_2=-T_*\nabla\bar Z_*(z)+O(\tau+\eta+\psi_1)$. All the remainders below are Taylor
remainders of analytic functions evaluated at points depending on the variables through
factors $\delta$, $\sqrt\eta$, $\varsigma$, so the bounds hold with the derivatives;
derivatives in $p$ produce factors $\delta$, in $\mathsf p$ factors $\sqrt\eta$. We also
use $\sqrt\eta+\delta+\tau\le C\theta^2$.

\emph{Transverse rows.} At $J_\perp=\mathsf g$ we have $\varpi_\perp=0$ and
$\partial_{J_\perp}\varpi_\perp=-\mathsf N+O(\tau)$, so
$\mathsf x'-\mathsf x=\varpi_\perp+O(\eta)=\sqrt\eta\,(-\mathsf N\mathsf p+O(\tau+\sqrt\eta))$.
Next,
\[
 \mathsf p'-\mathsf p=\frac{J_\perp'-J_\perp}{\sqrt\eta}
 -\frac{\mathsf g(\mathcal E,J_1')-\mathsf g(\mathcal E,J_1)}{\sqrt\eta}
 =\sqrt\eta\,\bigl(a_{2\perp}-\partial_{J_1}\mathsf g\,a_{21}\bigr)+O(\eta^{3/2}),
\]
and $\partial_{J_1}\mathsf g=\mathsf v+O(\tau)$. In the variables $(y,\mathsf x)$ the
argument $z$ differs from $(\vartheta_{*1}+y-\mathsf v\cdot\mathsf
x,\vartheta_{*\perp}+\frac12+\mathsf x)$ by $O(\tau)$, and
$\partial_{\mathsf x}U=\partial_{z_\perp}\bar Z_*-\mathsf v\,\partial_{z_1}\bar Z_*$,
$\partial_yU=\partial_{z_1}\bar Z_*$. This gives the first line of \eqref{eq:wm-step}.

\emph{Slow rows.} We have $y'-y=(z_1'-z_1)+\partial_{J_1}\mathsf g(J_1)\cdot(\mathsf
x'-\mathsf x)+[\partial_{J_1}\mathsf g(J_1')-\partial_{J_1}\mathsf g(J_1)]\cdot\mathsf x'$,
and the last term is $O(\eta)$. Expanding in $J_\perp-\mathsf g=\sqrt\eta\,\mathsf p$,
\[
 \varpi_1+\partial_{J_1}\mathsf g\cdot\varpi_\perp
 =\mathsf f(\mathcal E,J_1)+\sqrt\eta\,\bigl[\partial_{J_\perp}\varpi_1
 +(\partial_{J_1}\mathsf g)^{\mathsf T}\partial_{J_\perp}\varpi_\perp\bigr]\mathsf p+O(\eta)
 =\mathsf f(\mathcal E,J_1)+O(\eta)
\]
by \eqref{eq:wm-sym}. Hence $y'-y=\mathsf f(\mathcal E,J_1)+O(\eta)$, and $O(\eta)/\varsigma
=O(\delta)$. In $(\mathrm T_\iota)$, since $\mathsf f(\mathcal E,\mathsf j_\iota)=0$
exactly,
\[
 \frac{\mathsf f(\mathcal E,\mathsf j_\iota+\delta p)}{\varsigma}
 =\mathsf k_\iota(\tau)\,p+\tfrac12\,\partial^2_{J_1}\mathsf f(\mathcal E,\mathsf j_\iota)\,
 \mu\,p^2+O(\tau\mu^2),
\]
because $\delta/\varsigma=1/\tau$, $\delta^2/\varsigma=\mu$, $\delta^3/\varsigma=\tau\mu^2$;
and $\mathsf k_\iota(\tau)=\mathsf k_\iota(0)+O(\tau)$,
$\frac12\partial_{J_1}^2\mathsf f=-a_*c_*+O(\tau)$. In $(\mathrm C)$, by
Lemma~\ref{lem:wm-centring}, $\mathsf f(\mathcal E_*+u^2\ell,J_{*1}+up)=u^2a_*(\ell-c_*p^2)
+u^3F_3(u,\ell,p)$ with an analytic $F_3$, which gives the bound with the derivatives in
$\ell$. Finally $p'-p=(J_1'-J_1)/\delta=\varsigma a_{21}$ and
$a_{21}=-T_*\partial_yU(y,\mathsf x)+O(\tau+\eta+\psi_1)$. The commutation with
$y\mapsto y+1$ holds because $z_1$ is an angle and the other coordinates do not depend on
the lift.
\end{proof}

\begin{remark}\label{rem:wm-exact-roots}
The exact roots $\mathsf j_\iota(\tau)$ are essential in $(\mathrm T_\iota)$. If\/
$\mathsf j_\iota$ were replaced by $\mathsf j_\iota+O(\tau^2)$, for instance by the
expansion \eqref{eq:wm-roots}, the slow row would contain the term
$\partial_{J_1}\mathsf f\cdot O(\tau^2)/\varsigma=O(\tau^3)/(\tau^2\mu)=O(\tau/\mu)$, which
is not small when $\mu\to0$, that is, for $\tau\gg u$. With the exact roots the remainder of
the slow row contains no negative power of $\mu$, and the expansion is uniform up to
$\mu=0$.
\end{remark}

\subsection{The inner invariant graph}\label{ss:wm-graph}
Let $\mathsf x_0$, $U_0$ and $S$ be as in Lemma~\ref{lem:wm-potential}, and let
\[
 \Omega_y=\bigl(T_*\,\mathsf N^{1/2}S(y)\,\mathsf N^{1/2}\bigr)^{1/2},\qquad
 \omega_0=\inf_y\min\operatorname{spec}\Omega_y ,
\]
the positive square root of a positive definite symmetric matrix; $\Omega_y$ is analytic and
$1$-periodic in $y$, because the square root is analytic on the positive definite matrices.
We introduce the normal coordinates $\xi,\pi\in\R^{l-1}$ and $\nu=(\nu_-,\nu_+)$ by
\begin{equation}\label{eq:wm-normal}
 \mathsf x=\mathsf x_0(y)+\mathsf N^{1/2}\xi,\qquad\mathsf p=\mathsf N^{-1/2}\pi,\qquad
 \nu_-=\Omega_y\xi+\pi,\qquad\nu_+=\Omega_y\xi-\pi,
\end{equation}
and write $w=(y,p)$. For the frozen base the linearization of the transverse rows of
\eqref{eq:wm-step} at $(\mathsf x_0(y),0)$ is $\dot\xi=-\pi$, $\dot\pi=-\Omega_y^2\xi$, so
that $\dot\nu_\mp=\mp\Omega_y\nu_\mp$.

\begin{lemma}[the normal matrix]\label{lem:wm-omega}
$\omega_0>0$, and\/ $\sup_y\|\Omega_y-\Omega_0\|\le15\,|\mathsf v|^2\omega_0\le
\omega_0/(1280(k+3))$.
\end{lemma}

\begin{proof}
By Lemma~\ref{lem:wm-potential}(c) and\/ $|\mathsf v|\le\frac1{16}$,
$S(y)\ge4\pi^2\cdot0.45$, hence $\Omega_y^2\ge4\pi^2\cdot0.45\,T_*\lambda_{\min}(\mathsf N)$,
and $\|\Omega_y^2-\Omega_0^2\|\le48\pi^2T_*\|\mathsf N\|\,|\mathsf v|^2$. If $A_1,A_2$ are
positive definite and $X=A_1^{1/2}-A_2^{1/2}$, then $A_1^{1/2}X+XA_2^{1/2}=A_1-A_2$, and
$X=\int_0^\infty e^{-sA_1^{1/2}}(A_1-A_2)e^{-sA_2^{1/2}}ds$ gives\/
$\|X\|\le\|A_1-A_2\|/(2\omega_0)$ when both square roots are at least $\omega_0$. Hence
$\|\Omega_y-\Omega_0\|/\omega_0\le\|\Omega_y^2-\Omega_0^2\|/(2\omega_0^2)\le\frac{48}{3.6}\,
\frac{\|\mathsf N\|}{\lambda_{\min}(\mathsf N)}\,|\mathsf v|^2$, and by
Lemma~\ref{lem:wm-kernel}(b) the ratio of the eigenvalues of\/ $\mathsf N$ is at most
$1.1$. The last inequality follows from $|\mathsf v|\le3\tau_w/b_-$ and
\eqref{eq:wm-tolerance}.
\end{proof}

\begin{lemma}[the map in normal coordinates]\label{lem:wm-normal-form}
In each chart, on the set\/ $\mathcal D'=\{y\in\R,\ |p|\le2\mathsf r,\ |\nu|\le\nu_1\}$ with
a small $\nu_1>0$, the return map has the form
\begin{equation}\label{eq:wm-normal-form}
 w'=w+\varsigma\,\bigl(X(w)+\mathsf h(w,\nu)\bigr),\qquad
 \nu_\mp'=(1\mp\sqrt\eta\,\Omega_y)\,\nu_\mp+\sqrt\eta\,R_\mp(w,\nu),
\end{equation}
where $X(w)=(F(p),-T_*U_0'(y))$, and for $j\le k+2$
\[
 |\mathsf h|+\|\partial_w^j\mathsf h\|\le C(|\nu|+\theta_1),\qquad
 |R_\mp|+\|\partial_w^jR_\mp\|\le C(\theta_1+|\nu|^2),\qquad
 \|\partial_\nu R_\mp\|\le C(\theta_1+|\nu|),
\]
and all the derivatives of\/ $\mathsf h$ and $R_\mp$ of orders at most $k+2$ are bounded by
$C$; here $\partial_w^j$ denotes the derivatives of order $j$ in $w$ alone, and in
$(\mathrm C)$ the derivatives in $(w,\ell)$, and the last bound includes the derivatives in
$\ell$ as well. The functions are
$1$-periodic in $y$.
\end{lemma}

\begin{proof}
The slow rows of \eqref{eq:wm-step} give the first relation with
\[
 \mathsf h=\bigl(\mathsf e_y,\ -T_*\bigl[\partial_yU(y,\mathsf x)
 -\partial_yU(y,\mathsf x_0(y))\bigr]+\mathsf e_p\bigr),
\]
and the bracket is $O(|\xi|)$ with its derivatives in $y$. By \eqref{eq:wm-step},
\begin{align*}
 \xi'&=\xi+\sqrt\eta\,\bigl(-\pi+\mathsf N^{-1/2}\mathsf e_{\mathsf x}\bigr)
 -\mathsf N^{-1/2}\bigl(\mathsf x_0(y')-\mathsf x_0(y)\bigr),\\
 \pi'&=\pi+\sqrt\eta\,\bigl(-T_*\mathsf N^{1/2}\partial_{\mathsf x}U(y,\mathsf x)
 +\mathsf N^{1/2}\mathsf e_{\mathsf p}\bigr),
\end{align*}
where $\mathsf x_0(y')-\mathsf x_0(y)=O(\varsigma)=\sqrt\eta\,O(\theta)$ with the
derivatives, and
$T_*\mathsf N^{1/2}\partial_{\mathsf x}U(y,\mathsf x)=\Omega_y^2\xi+O(|\xi|^2)$. Then, with
the upper signs for $\nu_-$ and the lower ones for $\nu_+$,
\[
 \nu_\mp'=\Omega_y\xi'\pm\pi'+(\Omega_{y'}-\Omega_y)\,\xi'
 =\nu_\mp-\sqrt\eta\,\Omega_y(\pi\pm\Omega_y\xi)+\sqrt\eta\,R_\mp ,
\]
and $\pi+\Omega_y\xi=\nu_-$, $\pi-\Omega_y\xi=-\nu_+$. The remainder $R_\mp$ collects the
terms $O(\theta)$ coming from $\mathsf x_0(y')-\mathsf x_0(y)$, the terms
$O(\theta^2+\psi_1)$ coming from $\mathsf e_{\mathsf x},\mathsf e_{\mathsf p}$, the Taylor
remainder $O(|\nu|^2)$ of $\partial_{\mathsf x}U$, and the term
$(\Omega_{y'}-\Omega_y)\xi'/\sqrt\eta=O(\theta(|\nu|+\sqrt\eta))$. Each of them has the
stated bounds; the pure derivatives in $w$ do not destroy the factors $\theta_1$ or
$|\nu|^2$.
\end{proof}

\begin{proposition}[the inner graph]\label{prop:wm-graph}
There are $\varkappa\ge1$ and $\theta_*>0$ such that, if\/ $\theta_1\le\theta_*$, the
following holds in each chart, with constants independent of $\eta$ and of the position in
the range of the chart.
\begin{enumerate}[label=\textup{(\alph*)},leftmargin=*]
\item There is a function $\zeta:\R^2\to\R^{2(l-1)}$ of class $C^k$, $1$-periodic in $y$,
with\/ $\|\zeta\|_{C^k}\le C\theta_1$, such that its graph\/ $\mathcal M=\{\nu=\zeta(w)\}$
satisfies: $\mathcal P$ and\/ $\mathcal P^{-1}$ map the part of\/ $\mathcal M$ over
$|p|\le\mathsf r$ into\/ $\mathcal M$, and every orbit $(\mathsf V_i)_{i\in\Z}$ of\/ $\mathcal P$
with\/ $|p(\mathsf V_i)|\le\frac32\mathsf r$ and\/ $|\nu(\mathsf V_i)|\le\varkappa\theta_1$ for all $i$ lies
on\/ $\mathcal M$.
\item In $(\mathrm C)$ the function $\zeta$ is of class $C^k$ in $(w,\ell)$ with the same
bound. For a fixed $\eta$ it is of class $C^k$ also in the level and in the coefficients
of\/ $\Psi_1$, with bounds which may depend on $\eta$.
\item The restriction of\/ $\mathcal P$ to\/ $\mathcal M$, written in the variable $w$, is
the map
\[
 f_{\mathcal M}(w)=w+\varsigma\,\bigl(X(w)+\mathsf e_{\mathcal M}(w)\bigr),\qquad
 \|\mathsf e_{\mathcal M}\|_{C^k}\le C\theta_1 ,
\]
over\/ $|p|\le\mathsf r$, with the derivatives in $\ell$ in $(\mathrm C)$.
\end{enumerate}
\end{proposition}

\begin{proof}
We deduce the proposition from Theorem~\ref{thm:maps} with the step $\sqrt\eta$, the base
variables in the role of the central variables and $\nu_-,\nu_+$ in the role of $y_-,y_+$.
Theorem~\ref{thm:maps} requires fixed linear operators $A_\mp$, while the normal linear
part of \eqref{eq:wm-normal-form} depends on the base point. We freeze it: let
$\bar\Omega=\Omega_0$ and $A_\mp=1\mp\sqrt\eta\,\bar\Omega$, and put the difference
$\mp\sqrt\eta\,(\Omega_y-\bar\Omega)\nu_\mp$ into the remainder. Its derivative with respect
to $\nu$ is not small with $\theta_1$; it is small only by Lemma~\ref{lem:wm-omega}, that
is, by the tolerance, and this is where the second condition \eqref{eq:wm-tolerance} is
used.

\emph{Cut-offs.} Let $\chi_1(p)$ be a smooth function equal to one for $|p|\le\frac32\mathsf
r$ and to zero for $|p|\ge2\mathsf r$, let $\chi_2$ be a smooth function on
$\R^{2(l-1)}$ equal to one on the unit ball and to zero outside the ball of radius two, with
$|\nabla\chi_2|\le2$, and let $\chi_\nu(\nu)=\chi_2(\nu/(\varkappa\theta_1))$, where
$\varkappa$ is chosen below. On $\R^2\times\R^{2(l-1)}$ we consider the map
\[
 \tilde{\mathcal P}(w,\nu)=\bigl(w+\sqrt\eta\,\tilde R_w,\
 A_-\nu_-+\sqrt\eta\,\tilde R_-,\ A_+\nu_++\sqrt\eta\,\tilde R_+\bigr),
\]
\[
 \tilde R_w=\theta\,\chi_1(p)\bigl(X(w)+\chi_\nu\,\mathsf h(w,\nu)\bigr),\qquad
 \tilde R_\mp=\chi_1(p)\chi_\nu R_\mp(w,\nu)\mp\chi_\nu\,(\Omega_y-\bar\Omega)\,\nu_\mp .
\]
It coincides with $\mathcal P$ on the set $\{|p|\le\frac32\mathsf r,\
|\nu|\le\varkappa\theta_1\}$, since $\varsigma=\sqrt\eta\,\theta$.

\emph{Rescaling.} Let $\Lambda_1\ge1$ be a number chosen below, and let $c=\Lambda_1 w$,
$\nu=\theta_1\tilde\nu$. In the variables $(c,\tilde\nu)$ the map has the form
\eqref{eq:map-system} with the step $\sqrt\eta$, the operators $A_\mp$ and
\[
 R_c=\Lambda_1\,\tilde R_w(c/\Lambda_1,\theta_1\tilde\nu),\qquad
 \hat R_\mp=\theta_1^{-1}\,\tilde R_\mp(c/\Lambda_1,\theta_1\tilde\nu).
\]
For $\sqrt\eta\,\|\bar\Omega\|\le1$ the Euclidean norms satisfy
$\|A_-^i\|\le e^{-\sqrt\eta\,\omega_0i}$ and $\|A_+^{-i}\|\le e^{-\sqrt\eta\,\omega_0i/2}$,
so \ref{D1} holds with $M=1$ and the rate $\frac12\omega_0$ in place of $\mu$; let
$\epsilon_0=\omega_0/(64(k+3))$ be the corresponding number of Section~\ref{ss:maps-graph}.
If\/ $\frac12\omega_0>1$, the theorem, which is stated for $\mu\le1$, is applied with the
step $\frac12\omega_0\sqrt\eta$ and with the remainders divided by $\frac12\omega_0$; this
leads to the same conditions and conclusions.
By Lemma~\ref{lem:wm-normal-form}, \ref{D3} holds with $\varrho=C$, where $C$ is the constant
of the bound $|R_\mp(w,0)|\le C\theta_1$. On the support of $\chi_\nu$ we have
$|\nu|\le2\varkappa\theta_1$ and $|\nabla\chi_\nu|\le2/(\varkappa\theta_1)$. Using the bounds
of Lemma~\ref{lem:wm-normal-form} we estimate the blocks of $DR$:
\begin{gather*}
 \|\partial_cR_c\|\le C\theta,\qquad\|\partial_{\tilde\nu}R_c\|\le C\Lambda_1\theta\theta_1,
 \qquad\|\partial_c\hat R_\mp\|\le\frac{C\,(1+\varkappa+\varkappa^2\theta_1)}{\Lambda_1},\\
 \|\partial_{\tilde\nu}\hat R_\mp\|\le C\Bigl(\frac1\varkappa+\varkappa\theta_1\Bigr)
 +7\sup_y\|\Omega_y-\bar\Omega\| .
\end{gather*}
For instance, $\partial_\nu(\chi_\nu R_\mp)$ is bounded by $C(\theta_1+|\nu|)+|R_\mp|\,
|\nabla\chi_\nu|\le C(1+2\varkappa)\theta_1+2C(\theta_1+4\varkappa^2\theta_1^2)/(\varkappa
\theta_1)$, and the term $\chi_\nu(\Omega_y-\bar\Omega)\nu_\mp$ has the $\nu$-derivative at
most $(1+\sqrt2\,|\nu|\,|\nabla\chi_\nu|)\|\Omega_y-\bar\Omega\|\le7\,\|\Omega_y-\bar\Omega\|$
and the $w$-derivative $O(|\nu|)$; the factor $\sqrt2$ accounts for the passage from the
Euclidean norm of the pair $\nu=(\nu_-,\nu_+)$, in which the cut-off is defined, to the norm
$\max(|\nu_-|,|\nu_+|)$ of Theorem~\ref{thm:maps}.
The derivatives of $R$ of orders $2,\dots,k+2$ are bounded in terms of $\varkappa$,
$\Lambda_1$ and the data, because each derivative of $\chi_\nu$ in $\nu$ produces a factor
$(\varkappa\theta_1)^{-1}$, which is compensated by the rescaling $\nu=\theta_1\tilde\nu$
and by the bounds $R_\mp=O(\theta_1+|\nu|^2)$, $\mathsf h=O(|\nu|+\theta_1)$ on the support.

By Lemma~\ref{lem:wm-omega},
$7\sup\|\Omega_y-\bar\Omega\|\le7\omega_0/(1280(k+3))<\frac12\epsilon_0$. We choose
$\varkappa$ so large that $C/\varkappa\le\frac18\epsilon_0$ and
$12\varrho/(\frac12\omega_0)\le\frac12\varkappa$, then $\Lambda_1$ so large that the bound of
$\partial_c\hat R_\mp$ is at most $\frac18\epsilon_0$ for $\theta_1\le1$, and finally
$\theta_*$ so small that the remaining terms are at most $\frac18\epsilon_0$ and that
$2\varkappa\theta_*\le\nu_1$; the last condition ensures that the support of $\chi_\nu$ lies
in the set where\/ $\mathsf h$ and $R_\mp$ are defined. The norm of $DR$ with respect to the
norm $\max(|c|,|\tilde\nu_-|,|\tilde\nu_+|)$ does not exceed the largest of the sums of the
norms of the blocks in a row, and each of these sums is now at most $\frac78\epsilon_0$.
Thus \ref{D2} holds with $\epsilon\le\epsilon_0$, and Theorem~\ref{thm:maps} gives a graph
$\tilde\nu=\tilde\zeta(c)$ with $|\tilde\zeta|\le\frac12\varkappa$,
$\|D\tilde\zeta\|\le1$ and\/ $\|D^j\tilde\zeta\|\le C'_j$, $j\le k$, invariant under
$c\mapsto c+(\Lambda_1,0)$ by Theorem~\ref{thm:maps}(d). We put
$\zeta(w)=\theta_1\tilde\zeta(\Lambda_1 w)$; then $|\zeta|\le\frac12\varkappa\theta_1$ and
$\|D^j\zeta\|\le C'_j\Lambda_1^j\theta_1$. All these constants are independent of the step
$\sqrt\eta$ and of $\theta_1\le\theta_*$.

The map $\tilde{\mathcal P}$ is a homeomorphism of the whole space, since it is a small
Lipschitz perturbation of an invertible linear map in the rescaled variables. By
Theorem~\ref{thm:maps}(a), (b) every point of the graph lies on an orbit
$(u_i)_{i\in\Z}$ of $\tilde{\mathcal P}$ contained in the graph, so the graph is invariant
under $\tilde{\mathcal P}$ and $\tilde{\mathcal P}^{-1}$, and it contains every orbit with
bounded $\tilde\nu$. Over $|p|\le\mathsf r$ the graph lies in the set where
$\tilde{\mathcal P}=\mathcal P$, and a step changes $p$ by $O(\varsigma)$; this gives (a).
(b) In $(\mathrm C)$ we include $\ell$ in the central variables as a component with zero
velocity, after the substitution $\ell=\hat\ell(\tilde\ell/\Lambda_1)$, where
$\hat\ell:\R\to[\frac12\ell_-,2\ell_+]$ is smooth and $\hat\ell(s)=s$ on
$[\frac23\ell_-,\frac32\ell_+]$; by Lemma~\ref{lem:wm-normal-form} the estimates above hold
with $\partial_c$ including $\partial_{\tilde\ell}$ (Remark~\ref{rem:maps}(2)). For a fixed
$\eta$ the map depends analytically on the level and on the coefficients of\/ $\Psi_1$, with
derivatives bounded by a constant depending on $\eta$; these parameters are included in the
same way with a scaling factor depending on $\eta$. (c) The restriction is
$w'=w+\varsigma(X(w)+\mathsf h(w,\zeta(w)))$; by the bounds of $\mathsf h$ and of $\zeta$
and the chain rule, $\mathsf e_{\mathcal M}=\mathsf h(\cdot,\zeta(\cdot))$ is $O(\theta_1)$
in $C^k$.
\end{proof}

\begin{remark}\label{rem:wm-maps}
Theorem~\ref{thm:maps} as stated does not apply directly, for two reasons: the normal
linear part $1\mp\sqrt\eta\,\Omega_y$ depends on the base point, and the size $\epsilon$ of
the derivative of the remainder must be less than $\epsilon_0$, which is proportional to
$1/(k+3)$, in all the directions at once. The first point is settled by freezing
$\Omega_y$, which costs the quantity $\sup\|\Omega_y-\Omega_0\|$ in $\epsilon$; it is
small relative to $\omega_0$ only because the base-dependence of $\Omega_y$ is of order
$|\mathsf v|^2$, that is, by the tolerance. This is why \eqref{eq:wm-tolerance} contains a
condition depending on $k$, and why $k$ is fixed. The second point is settled by the two
rescalings $c=\Lambda_1 w$, $\nu=\theta_1\tilde\nu$, which also give the bound $O(\theta_1)$
in $C^k$, instead of the bound $O(1)$ which a direct application would give for the
derivatives of order at least two. A direct contraction argument, with the norms
$\|1\mp\sqrt\eta\,\Omega_y\|$ along the orbits, would avoid the $k$-dependent condition; we
do not need it.
\end{remark}

The complementary directions are obtained from the linearization along the orbits of the
graph; here no freezing is needed. Let $\mathcal U_\varkappa=\{|p|\le\frac32\mathsf r,\
|\nu|\le\varkappa\theta_1\}$.

\begin{lemma}[complementary directions]\label{lem:wm-fibres}
After decreasing $\theta_*$ the following holds. Let $(\mathsf V_i)_{i\ge0}$ be an orbit of\/
$\mathcal P$ on\/ $\mathcal M\cap\mathcal U_\varkappa$, and $\gamma=\frac14\omega_0$.
\begin{enumerate}[label=\textup{(\alph*)},leftmargin=*]
\item For every $\Delta^0\in\R^{l-1}$ there is exactly one sequence of tangent vectors
$\Delta_i$, $i\ge0$, with the components $(\Delta w_i,\Delta\nu_{-,i},\Delta\nu_{+,i})$, such
that
\[
 \Delta_{i+1}=D\mathcal P(\mathsf V_i)\,\Delta_i,\qquad\Delta\nu_{-,0}=\Delta^0,\qquad
 \sup_ie^{\gamma\sqrt\eta\,i}|\Delta_i|<\infty .
\]
It satisfies\/ $|\Delta_i|\le2|\Delta^0|e^{-\gamma\sqrt\eta\,i}$ and
\begin{equation}\label{eq:wm-fibre}
 |\Delta w_0|+|\Delta\nu_{+,0}|\le C\theta_1|\Delta^0| .
\end{equation}
The vectors $\Delta_0$ form a subspace\/ $\mathsf E^s(\mathsf V_0)$ of dimension $l-1$, and
$D\mathcal P(\mathsf V_0)\mathsf E^s(\mathsf V_0)=\mathsf E^s(\mathsf V_1)$.
\item The same holds for orbits $(\mathsf V_i)_{i\le0}$ and the inverse map, with the roles of
$\nu_-$ and $\nu_+$ exchanged; the subspace is denoted by\/ $\mathsf E^u(\mathsf V_0)$.
\item The subspaces $T_{\mathsf V}\mathcal M$, $\mathsf E^s(\mathsf V)$ and $\mathsf E^u(\mathsf V)$, as far as they
are defined, are linearly independent; if both $\mathsf E^s(\mathsf V)$ and $\mathsf E^u(\mathsf V)$ are
defined, the tangent space of the section is the direct sum $T_{\mathsf V}\mathcal M\oplus\mathsf
E^s(\mathsf V)\oplus\mathsf E^u(\mathsf V)$.
\end{enumerate}
\end{lemma}

\begin{proof}
By Lemma~\ref{lem:wm-normal-form} and $|\zeta|\le\frac12\varkappa\theta_1$, at the points
of\/ $\mathcal M\cap\mathcal U_\varkappa$ the derivative of\/ $\mathcal P$ has the blocks
\[
 D\mathcal P=\begin{pmatrix}1+\sqrt\eta\,\alpha_{ww}&\sqrt\eta\,\alpha_{w\nu}\\
 \sqrt\eta\,\alpha_{\nu w}&\diag(1-\sqrt\eta\,\Omega_y,1+\sqrt\eta\,\Omega_y)
 +\sqrt\eta\,\alpha_{\nu\nu}\end{pmatrix},
\]
with all the matrices $\alpha$ bounded by $\mathsf c_1\theta_1$, $\mathsf c_1=C(1+\varkappa)$: the
base row is $\varsigma(X+\mathsf h)=\sqrt\eta\,\theta(X+\mathsf h)$; the $w$-derivative of
the normal rows is $\sqrt\eta\,(\pm\partial_y\Omega_y\,\nu+\partial_wR)=O(\sqrt\eta\,
\theta_1)$; and $\partial_\nu R=O(\theta_1+|\nu|)$. Let $B_{\mp,i}$ be the diagonal normal
blocks at $\mathsf V_i$ including $\sqrt\eta\,\alpha_{\nu\nu}$; then $\|B_{-,i}\|\le1-3\gamma\sqrt\eta$
and $\|B_{+,i}^{-1}\|\le1-3\gamma\sqrt\eta$ for small $\theta_1$ and $\eta$, in the
Euclidean norm, since $\Omega_y\ge\omega_0=4\gamma$. A sequence with
$\sup_ie^{\gamma\sqrt\eta i}|\Delta_i|<\infty$ is a solution if and only if
\[
\begin{aligned}
 \Delta w_i&=-\sqrt\eta\sum_{j\ge i}\bigl(\alpha_{ww}\Delta w_j+\alpha_{w\nu}\Delta\nu_j\bigr),\\
 \Delta\nu_{-,i}&=\Phi_-(i,0)\Delta^0+\sqrt\eta\sum_{0\le j<i}\Phi_-(i,j+1)\,
 (\alpha_{\nu w}\Delta w_j+\alpha'_{\nu\nu}\Delta\nu_j)_-,\\
 \Delta\nu_{+,i}&=-\sqrt\eta\sum_{j\ge i}\Phi_+(i,j+1)\,(\alpha_{\nu w}\Delta w_j
 +\alpha'_{\nu\nu}\Delta\nu_j)_+ ,
\end{aligned}
\]
where the matrices are evaluated at $\mathsf V_j$, $\alpha'_{\nu\nu}$ is the off-diagonal part of
$\alpha_{\nu\nu}$, $\Phi_-(i,j)=B_{-,i-1}\cdots B_{-,j}$ and
$\Phi_+(i,j)=B_{+,i}^{-1}\cdots B_{+,j-1}^{-1}$ for $j>i$; the first and the third
relation are obtained by summing the recursion from $i$ to infinity, the sums converge
because of the weight. In the norm $\sup_ie^{\gamma\sqrt\eta\,i}|\Delta_i|$ the linear part
of the right-hand side has the norm at most $C\mathsf c_1\theta_1/\gamma$: for instance
$\sqrt\eta\sum_{j\ge i}e^{-\gamma\sqrt\eta j}\le2e^{-\gamma\sqrt\eta i}/\gamma$, and
$\sqrt\eta\sum_{j<i}(1-3\gamma\sqrt\eta)^{i-1-j}e^{-\gamma\sqrt\eta j}\le
3e^{-\gamma\sqrt\eta i}/\gamma$. For small $\theta_1$ this is at most $\frac12$, while
$|\Phi_-(i,0)\Delta^0|\le e^{-3\gamma\sqrt\eta i}|\Delta^0|$. The contraction gives
the solution, the bound $2|\Delta^0|$ for its norm, and \eqref{eq:wm-fibre} from the
first and the third relation at $i=0$. The uniqueness and the linearity in $\Delta^0$ give
the subspace, and the shift of the index gives the invariance. (b) is (a) for the inverse
map. (c) By \eqref{eq:wm-fibre} and\/ $\|D\zeta\|\le C\theta_1$ the three subspaces are
graphs with slopes $O(\theta_1)$ over the coordinate subspaces of $w$, $\nu_-$ and $\nu_+$,
so they are independent for small $\theta_1$, and the dimensions add up to $2l$ if all three
are defined.
\end{proof}

\subsection{The inner map}\label{ss:wm-inner}
We work on the annuli\/ $\mathcal A_\rho=\{y\in\R/\Z,\ |p|<\rho\}$ of the base, with
$\rho\le\mathsf r$; we identify\/ $\mathcal M$ over\/ $\mathcal A_{\mathsf r}$ with this
annulus by the variable $w$.

\begin{lemma}[exactness of the inner map]\label{lem:wm-inner}
Let\/ $\theta_1\le\theta_*$.
\begin{enumerate}[label=\textup{(\alph*)},leftmargin=*]
\item The restriction of the form $\delta^{-1}J\cdot dz$ to\/ $\mathcal M$ has the
differential $m\,dp\wedge dy$, where
\[
 m=1+\theta\sum_{i\ge2}\bigl(\partial_p\mathsf p_i\,\partial_y\mathsf x_i
 -\partial_y\mathsf p_i\,\partial_p\mathsf x_i\bigr)=1+O_{C^{k-1}}(\theta\theta_1),
\]
the functions $\mathsf x,\mathsf p$ being taken on\/ $\mathcal M$.
\item Let $\hat p(y,p)=\int_0^pm(y,s)\,ds$. Then $(y,\hat p)$ are coordinates on\/
$\mathcal A_{\mathsf r}$, $\hat p-p=O_{C^{k-1}}(\theta\theta_1)$, and in these coordinates
the map $f_{\mathcal M}$ of Proposition~\textup{\ref{prop:wm-graph}(c)} is exact on\/
$\mathcal A_{\mathsf r/2}$ in the sense of \eqref{eq:exact} with respect to the form
$\hat p\,dy$, with a primitive which is a function on the annulus.
\item In the coordinates $(y,\hat p)$,
$f_{\mathcal M}=\id+\varsigma\,(X+\hat{\mathsf e}_{\mathcal M})$ with\/
$\|\hat{\mathsf e}_{\mathcal M}\|_{C^{k-2}}\le C\theta_1$, where $X$ is the Hamiltonian
field, with respect to $d\hat p\wedge dy$, of the function
\begin{equation}\label{eq:wm-limit}
\begin{aligned}
 \mathcal K^\mu_\iota(y,p)&=\tfrac12\,\mathsf k_\iota(0)\,p^2-\tfrac13\,a_*c_*\,\mu\,p^3
 +T_*U_0(y)&&\text{in }(\mathrm T_\iota),\\
 \mathcal G_\ell(y,p)&=a_*\bigl(\ell p-\tfrac13c_*p^3\bigr)+T_*U_0(y)&&\text{in }
 (\mathrm C),
\end{aligned}
\end{equation}
with the derivatives in $\ell$ in $(\mathrm C)$; no negative power of $\mu$ enters the bound
in $(\mathrm T_\iota)$.
\end{enumerate}
\end{lemma}

\begin{proof}
(a) By Lemma~\ref{lem:wm-form},
$d(\delta^{-1}J\cdot dz)=dp\wedge dy+\theta\sum d\mathsf p_i\wedge d\mathsf x_i$, and we
restrict it to\/ $\mathcal M$. There $\mathsf p=\mathsf N^{-1/2}\pi$ and
$\mathsf x-\mathsf x_0(y)=\mathsf N^{1/2}\xi$ are linear in $\zeta=O_{C^k}(\theta_1)$, while
$\mathsf x_0$ is bounded in $C^k$.

(b) Since $m=1+O(\theta\theta_1)$, the map $(y,p)\mapsto(y,\hat p)$ is a diffeomorphism of
the annulus onto its image for small $\theta_1$, and $d\hat p\wedge dy=m\,dp\wedge dy$. Let
$\beta$ be the restriction of the form $p\,dy+\theta\,\mathsf p\cdot d\mathsf x$ to\/
$\mathcal M$. The form $\beta-\hat p\,dy$ is closed on the annulus, so
$\beta-\hat p\,dy=dL+\lambda_0\,dy$, where $\lambda_0$ is its integral over the circle
$p=0$ and $L$ is a function on the annulus, obtained by integration along paths. By
Lemma~\ref{lem:wm-form}, the restriction of $\delta^{-1}J\cdot dz$ to\/ $\mathcal M$ is
$\hat p\,dy+\lambda_1dy+dL_1$, with $\lambda_1=\lambda_0+\mathsf j/\delta$ and
$L_1=L+\Phi/\delta$. By Lemma~\ref{lem:wall-return}(a), $\mathcal P^*(J\cdot dz)-J\cdot dz=dS$
with a function $S$ on the section. On $\mathcal A_{\mathsf r/2}$ we have
$\mathcal P=f_{\mathcal M}$ on\/ $\mathcal M$, and its image lies in
$\mathcal A_{\mathsf r}$, so
\[
 f_{\mathcal M}^*(\hat p\,dy)-\hat p\,dy=d\Bigl(\frac S\delta-\lambda_1\,(y\circ
 f_{\mathcal M}-y)-L_1\circ f_{\mathcal M}+L_1\Bigr),
\]
where $y\circ f_{\mathcal M}-y$ is the increment on the lift, a function on the annulus
because a step moves $y$ by $O(\varsigma)$. The constant $\lambda_1$ may be large; it does
not matter. This is the exactness, with a primitive defined on the whole annulus, so that
loops which wind around it are admissible.

(c) By Proposition~\ref{prop:wm-graph}(c) the increment of $w$ is
$\varsigma(X+\mathsf e_{\mathcal M})$; the increment of the function $\hat p-p$ along a step
is bounded, with $k-2$ derivatives, by $\|\hat p-p\|_{C^{k-1}}\cdot C\varsigma=
O(\varsigma\theta\theta_1)$. The field $X=(F(p),-T_*U_0'(y))$ is the Hamiltonian field of
\eqref{eq:wm-limit}, and replacing $p$ by $\hat p$ in its arguments costs
$O(\theta\theta_1)$.
\end{proof}

\subsection{The cycles}\label{ss:wm-cycles}
Let $z^*_{\mathrm{in}}=(\vartheta_{*1},\vartheta_{*\perp}+\frac12)$ and
$z^*_{\mathrm{out}}=(\vartheta_{*1}+\frac12,\vartheta_{*\perp}+\frac12)$; these are the
critical points of\/ $\bar Z_*$ where the first harmonic has its maximum, respectively its
minimum, and the others their minima. Let $q^0_{\mathrm{in}}=-\sigma c_*^{-1/2}$ and
$q^0_{\mathrm{out}}=\sigma c_*^{-1/2}$.

\begin{proposition}[cycles near the turning point]\label{prop:wm-cycles}
If\/ $\tau_1$, $\eta_1$ and $\psi_1$ are small enough, then for $0<\eta\le\eta_1$,
$u\sqrt{\ell_-}\le\tau\le\tau_1$ and\/ $\Psi_1$ as above the return map of the level
$\mathcal E_*+\tau^2$ has two fixed points
\[
 J_1=J_{*1}+\tau\,q_\iota(\tau,\beta),\qquad J_\perp=J_{\perp,\iota}(\tau,\beta),\qquad
 z=z_\iota(\tau,\beta),\qquad\beta=\eta/\tau^2,\quad\iota\in\{\mathrm{in},\mathrm{out}\},
\]
where $q_\iota$, $J_{\perp,\iota}$, $z_\iota$ are analytic functions of $(\tau,\beta)$ near
the origin and of the coefficients of\/ $\Psi_1$, $q_\iota(0,0)=q^0_\iota$ and
$z_\iota(0,0)=z^*_\iota$ for\/ $\Psi_1=0$. There is $\epsilon>0$, independent of $\eta$ and
$\tau$, such that these are the only fixed points with\/ $|q-q^0_\iota|\le\epsilon$,
$|z-z^*_\iota|\le\epsilon$ and\/ $|J_\perp-J_{*\perp}|\le\epsilon$, where
$J_1=J_{*1}+\tau q$. The corresponding orbits $\gamma_\iota$ are simple cycles with
the winding $(\sigma,0)$. Their periods are
\begin{equation}\label{eq:wm-period}
 \mathcal T_\iota=T_*+\tau\,\mathsf A_\iota(\beta)+\tau^2\,\mathsf B_\iota(\tau,\beta),
 \qquad\mathsf A_\iota(0)=\frac{\sigma T_*'\,(1,\mathsf v)\cdot b}{T_*}\,q^0_\iota ,
\end{equation}
with analytic functions $\mathsf A_\iota$, $\mathsf B_\iota$; we have\/
$|\mathsf A_\iota(0)|=|T_*'|\sqrt{2/\mathcal E_0''(e_*)}$, $\mathsf A_{\mathrm{in}}(0)>0>
\mathsf A_{\mathrm{out}}(0)$, and for a fixed $\eta$
\begin{equation}\label{eq:wm-twist}
 \frac{d\mathcal T_\iota}{d\mathcal E}=\frac1{2\tau}\bigl(\mathsf A_\iota(0)
 +O(\tau+\beta)\bigr)\ne0 .
\end{equation}
For every $\tau_0\in(0,\tau_1)$, if $\eta_1$ and $\psi_1$ are small enough, depending on
$\tau_0$, then for $\tau_0\le\tau\le\tau_1$ these are the regular cycles
$\gamma^\sigma(e_\iota(\tau))$ of Proposition~\textup{\ref{prop:wall-regular}}.
\end{proposition}

\begin{proof}
A fixed point is a solution of $\varpi(\mathcal E,J)+\eta a_1=0$, $a_2=0$. Since
$\partial_{J_\perp}\varpi_\perp$ is invertible, the transverse angular equations have, in a
neighbourhood of $J_{*\perp}$, the unique solution
$J_\perp=\mathsf g(\mathcal E,J_1)+\eta\,\mathsf g_1(z,\mathcal E,J_1,\eta)$ with an
analytic $\mathsf g_1$, and then the first angular equation becomes
$\mathsf f(\mathcal E,J_1)+\eta B_1=0$ with an analytic $B_1$. With $J_1=J_{*1}+\tau q$ and
$\eta=\beta\tau^2$ we divide this equation by $\tau^2$ and the momentum equations by $\eta$
(they contain the exact factor $\eta$). The resulting functions are analytic in
$(z,q,\tau,\beta)$ and in the coefficients of\/ $\Psi_1$, and at $\tau=\beta=0$,
$\Psi_1=0$ they are
\[
 a_*(1-c_*q^2)=0,\qquad-T_*\nabla\bar Z_*(z)=0 .
\]
At the solution $(q^0_\iota,z^*_\iota)$ the Jacobian matrix is block triangular, and its
determinant is
\[
 -2a_*c_*\,q^0_\iota\,\det\bigl(-T_*\nabla^2\bar Z_*(z^*_\iota)\bigr)\ne0 .
\]
The implicit function theorem
gives the solutions and their local uniqueness; the range of the chart is admissible,
because $0<\beta\le u/\ell_-$. The orbits cross the section once in a period, $x$ is
monotone on them since $e$ is close to $e_*>0$, and $z$ returns to its value on the lift;
this gives the simplicity and the winding.

The period is the time of the turn, $T(e)+\eta a_3$, with $e=\mathcal E-\frac12J\cdot DJ$.
At the fixed point $J-J_*=\tau q(1,\mathsf v)+O(\tau^2)$ by Lemma~\ref{lem:wm-centring}(a),
so $e-e_*=-DJ_*\cdot(J-J_*)+O(\tau^2)=\tau q\,\sigma b\cdot(1,\mathsf v)/T_*+O(\tau^2)$,
since $DJ_*=-\sigma b/T_*$; this gives \eqref{eq:wm-period}. By the expressions of $c_*$ and
$J_{0,1}'$ in Lemma~\ref{lem:wm-centring}, $(1,\mathsf v)\cdot b=\mathsf k/(D^{-1}b)_1$ and
$\Theta_*|\mathsf k|=1$ we get $|\mathsf A_\iota(0)|=|T_*'|\sqrt{2/\mathcal E_0''(e_*)}$, and
the signs follow from $T_*'<0$, $(1,\mathsf v)\cdot b>0$. For a fixed $\eta$ we have
$\tau\,d\beta/d\tau=-2\beta$, hence
$d\mathcal T_\iota/d\tau=\mathsf A_\iota(\beta)-2\beta\mathsf A_\iota'(\beta)+O(\tau)$,
and $d\mathcal T_\iota/d\mathcal E$ is this quantity divided by $2\tau$; since $\beta\le
u/\ell_-$, \eqref{eq:wm-twist} follows. At $\beta=0$ the functions $q_\iota$ do not depend
on\/ $\Psi_1$, because the map does not.

For $\tau\in[\tau_0,\tau_1]$ and $\eta\to0$, $\psi_1\to0$, the fixed point tends, uniformly
in $\tau$, to the solution with $\beta=0$, which is the point of the branch over $e_\iota(\tau)$ (by
Lemma~\ref{lem:wm-roots}) with $z$ a critical point of\/ $\bar Z_{e_\iota(\tau)}$, the
continuation of $z^*_\iota$. It is the point $z_0(e_\iota(\tau))$ of
\eqref{eq:wall-selected}: on the outer part all the harmonics are at their minima, and on
the inner part the first one is at its maximum and the others at their minima. By the
uniqueness in Proposition~\ref{prop:wall-regular}(a), applied to the compact set of the
values $e_\iota(\tau)$, $\tau_0\le\tau\le\tau_1$, the fixed points coincide for small $\eta$
and $\psi_1$.
\end{proof}

\begin{lemma}[hyperbolicity]\label{lem:wm-saddles}
After decreasing $\tau_1,\eta_1,\psi_1$ the following holds.
\begin{enumerate}[label=\textup{(\alph*)},leftmargin=*]
\item In $(\mathrm T_\iota)$ the field $X$ of \eqref{eq:wm-limit} has the hyperbolic
equilibrium $O_\iota=(y_\iota,0)$, $y_{\mathrm{in}}=0$, $y_{\mathrm{out}}=\frac12$, for every
$\mu\in[0,\mu_+]$. The map $f_{\mathcal M}$ has a fixed point near $O_\iota$ with two
positive multipliers, one less and one greater than one; it is the fixed point of the cycle
$\gamma_\iota$ of Proposition~\textup{\ref{prop:wm-cycles}}.
\item In $(\mathrm C)$, for $\ell\in[\ell_-,\ell_+]$, the field of\/ $\mathcal G_\ell$ has
exactly two equilibria which are saddles, $O_{\mathrm{in}}(\ell)=(0,-\sigma\mathsf d_\ell)$
and $O_{\mathrm{out}}(\ell)=(\frac12,\sigma\mathsf d_\ell)$, $\mathsf d_\ell=\sqrt{\ell/c_*}$;
the map $f_{\mathcal M}$ has fixed points near them with the same properties, and these are
the fixed points of the cycles $\gamma_\iota$ for $\tau=u\sqrt\ell$.
\item The cycles $\gamma_\iota$ are hyperbolic in their levels; the return map has $l$
multipliers inside and $l$ outside the unit circle.
\end{enumerate}
\end{lemma}

\begin{proof}
(a) The linearization of $X$ at $(y_\iota,0)$ has the determinant
$\mathsf k_\iota(0)\,T_*U_0''(y_\iota)<0$, by Lemma~\ref{lem:wm-potential}(b) and the signs
of\/ $\mathsf k_\iota(0)$; it does not depend on $\mu$. Suppose the assertion fails. Then
there are sequences with $\tau_1,\eta,\psi_1\to0$ for which it fails; then
$\theta_1\to0$, $\varsigma\to0$, and we may assume that $\mu$ converges. By
Lemma~\ref{lem:wm-inner}(c) and Remark~\ref{rem:saddle-step}(2),
Proposition~\ref{prop:saddle-step}(a) applies and gives a fixed point near $O_\iota$ whose
multipliers are off the unit circle; since the map is area-preserving and close to the
identity, they are real, positive, and their product is one. The fixed point lies on
$\mathcal M$ and is a fixed point of\/ $\mathcal P$. In the original variables it has
$J_1=\mathsf j_\iota(\tau)+\delta p$ with $p=o(1)$, hence
$(J_1-J_{*1})/\tau=q^0_\iota+O(\tau)+\mu\,p\to q^0_\iota$,
$J_\perp=\mathsf g(\mathcal E,J_1)+\sqrt\eta\,\mathsf p\to J_{*\perp}$, and $z\to z^*_\iota$
because $\mathsf x=\mathsf x_0(y)+O(\theta_1)$ and $\mathsf x_0(y_\iota)=0$. By the uniqueness in
Proposition~\ref{prop:wm-cycles} it is the fixed point of $\gamma_\iota$; this contradicts
the assumption.

(b) The equilibria satisfy $a_*(\ell-c_*p^2)=0$, $U_0'(y)=0$, that is,
$p=\pm\mathsf d_\ell$ and $y\in\{0,\frac12\}$. The Hessian at such a point is
$\diag(T_*U_0''(y),-2a_*c_*p)$; it is indefinite exactly when $U_0''(y)$ and $-a_*p$ have
opposite signs, that is, since $\sign a_*=\sigma$ and $U_0''(0)<0<U_0''(\frac12)$, at the
two indicated points. The rest is proved as (a): the step is
$\varsigma=u^2$ and $\theta_1=\sqrt u+\psi_1$; the fixed point has
$(J_1-J_{*1})/\tau=p/\sqrt\ell\to\mp\sigma c_*^{-1/2}$, which identifies it.

(c) At the fixed point $\mathsf V$ of $\gamma_\iota$ the subspaces $T_{\mathsf V}\mathcal M$, $\mathsf
E^s(\mathsf V)$, $\mathsf E^u(\mathsf V)$ of Lemma~\ref{lem:wm-fibres} are invariant under $D\mathcal P(\mathsf V)$.
On $T_{\mathsf V}\mathcal M$ the multipliers are those of (a) or (b); on $\mathsf E^s(\mathsf V)$ all the
iterates decay, so the spectral radius is less than one, and on $\mathsf E^u(\mathsf V)$ the same
holds for the inverse. By Lemma~\ref{lem:wm-fibres}(c) these are all the multipliers.
\end{proof}

By (a), (b) and Proposition~\ref{prop:wm-cycles}, the cycles of the fixed points of
$f_{\mathcal M}$ in the charts $(\mathrm T_\iota)$ and $(\mathrm C)$ are the same cycles
$\gamma_\iota$ on the common levels. Thus each part of the branch continues, as a family of
cycles hyperbolic in their levels and with a twist, down to the level
$\mathcal E_*+\ell_-\eta^{2/3}$.

\subsection{Loops}\label{ss:wm-loops}
Let $\mathsf w_\iota(y)=\sign\mathsf k_\iota(0)\,T_*\bigl(U_0(y_\iota)-U_0(y)\bigr)$; by
Lemma~\ref{lem:wm-potential}(b), $\mathsf w_\iota\ge0$, it vanishes only at $y_\iota+\Z$,
and $\max\mathsf w_\iota=2T_*\mathsf a_1$. We choose
\begin{equation}\label{eq:wm-r}
 \mathsf r=1+2\max\Bigl\{\Bigl(\frac{2T_*\mathsf a_1}{|a_*|\sqrt{c_*}}\Bigr)^{1/2},\
 \Bigl(\frac{\ell_+}{c_*}\Bigr)^{1/2}\Bigr\}.
\end{equation}

\begin{lemma}[the limit loops]\label{lem:wm-loop-limit}
Let $\mu\in[0,\mu_+]$ and let $\Pi_\iota$ be the closed half-line of the values $p$ with
$\sigma\,\mathsf k_\iota(0)\,p\le0$. The field of\/ $\mathcal K^\mu_\iota$ has a homoclinic
orbit\/ $\Gamma_\iota^\mu$ of the saddle $O_\iota$, which makes one turn in $y$; it is the
graph $p=P^\mu_\iota(y)$, $y\in(y_\iota,y_\iota+1)$, of the unique solution in $\Pi_\iota$ of
\[
 \tfrac12\,|\mathsf k_\iota(0)|\,p^2+\tfrac13\,|a_*|c_*\,\mu\,|p|^3=\mathsf w_\iota(y) ,
\]
and\/ $|P^\mu_\iota|<\frac12\mathsf r$. On\/ $\Gamma^\mu_\iota$ the velocity $\dot y$ does
not vanish, and on the window\/ $\mathsf I_\iota=[y_\iota+\frac14,y_\iota+\frac34]$ it is
bounded away from zero uniformly in $\mu$.
\end{lemma}

\begin{proof}
Multiplied by $\sign\mathsf k_\iota(0)$, the level of $O_\iota$ is
$\sign\mathsf k_\iota(0)\,(\frac12\mathsf k_\iota(0)p^2-\frac13a_*c_*\mu p^3)=\mathsf
w_\iota(y)$. For $p\in\Pi_\iota$ we have $\sign p=-\sigma\sign\mathsf k_\iota(0)$, hence
$-\sign\mathsf k_\iota(0)\,a_*p^3=|a_*|\,|p|^3$, and the left-hand side is the expression in
the lemma, a strictly increasing function of\/ $|p|$ on $\Pi_\iota$ which vanishes at
$p=0$. Hence for every $y$ there is exactly one solution in $\Pi_\iota$; it is bounded by
$(2\max\mathsf w_\iota/|\mathsf k_\iota(0)|)^{1/2}<\frac12\mathsf r$, and it is analytic in
$y\notin y_\iota+\Z$ by the implicit function theorem, since the derivative
$\dot y=\partial_p\mathcal K^\mu_\iota=p\,(\mathsf k_\iota(0)-a_*c_*\mu p)$ vanishes on
$\Pi_\iota$ only at $p=0$. In fact $\dot y$ has the sign $-\sigma$ on $\Pi_\iota$ for
$p\ne0$: there $\sign p=-\sigma\sign\mathsf k_\iota(0)$, and the bracket has the sign of\/
$\mathsf k_\iota(0)$, since $\sign a_*=\sigma$. Thus $y$ is strictly monotone on the curve,
which is therefore one orbit; on the lift it is asymptotic to $O_\iota+(1,0)$ in the past
and to $O_\iota$ in the future if $\sigma=1$, and the other way round if $\sigma=-1$. On the
window $\mathsf w_\iota$ is bounded from below, so $|P^\mu_\iota|$ and\/ $|\dot y|$ are
bounded away from zero, uniformly on the compact set of the values of $\mu$.
\end{proof}

\begin{proposition}[loops near the turning point]\label{prop:wm-loops}
If\/ $\tau_1$, $\eta_1$, $\psi_1$ are small enough, then for $0<\eta\le\eta_1$, $\tau$ in
the range of the charts $(\mathrm T_\iota)$ and\/ $\Psi_1$ as above the following holds for
each of the two cycles $\gamma_\iota$. In the coordinates $(y,\hat p)$ of
Lemma~\textup{\ref{lem:wm-inner}} the unstable and the stable curve of the fixed point of
$f_{\mathcal M}$ have arcs $\Gamma_u,\Gamma_s$, which begin on the lift at the image of this
point under $y\mapsto y+1$ and at the point itself, respectively, if $\sigma=1$, and at the
point and at its image if $\sigma=-1$, in accordance with the orientation of the loop in
Lemma~\textup{\ref{lem:wm-loop-limit}}, and which are graphs $\hat p=h_u(y)$,
$\hat p=h_s(y)$ over a neighbourhood of the window\/ $\mathsf I_\iota$, such that:
\begin{enumerate}[label=\textup{(\alph*)},leftmargin=*]
\item $h_u,h_s\to P^\mu_\iota$ in $C^2$ as $\tau_1,\eta,\psi_1\to0$, uniformly; for a fixed
$\eta$ they are of class $C^{k-3}$ in $y$, in the level and in the coefficients of\/
$\Psi_1$;
\item the conclusions of Lemma~\textup{\ref{lem:splitting}} hold for the window\/
$\mathsf I_\iota$ and the splitting function $g^{\mathrm{loop}}_\iota=h_u-h_s$: every
interval $[q,Q_u(q)]\subset\mathsf I_\iota$ contains a zero of $g^{\mathrm{loop}}_\iota$, and
if there is no point of\/ $\mathsf I_\iota$ at which $g^{\mathrm{loop}}_\iota$ vanishes with
its first two derivatives, then $g^{\mathrm{loop}}_\iota$ has a simple zero in\/
$\mathsf I_\iota$.
\end{enumerate}
\end{proposition}

\begin{proof}
Suppose that the assertion is false. Then there is a sequence of maps $f_{\mathcal M}$ with
$\tau_1,\eta,\psi_1\to0$ for which one of the conclusions fails; we may assume that
$\mu\to\mu_\infty\in[0,\mu_+]$. Then $\theta_1\to0$ and $\varsigma\to0$, and by
Lemma~\ref{lem:wm-inner}(c) the maps, written in $(y,\hat p)$, satisfy
$\varsigma^{-1}\|f_{\mathcal M}-\id-\varsigma X_\infty\|_{C^{k-2}}\to0$ on
$\mathcal A_{\mathsf r/2}$, where $X_\infty$ is the field of\/
$\mathcal K^{\mu_\infty}_\iota$; the loop of Lemma~\ref{lem:wm-loop-limit} lies in
$\mathcal A_{\mathsf r/2}$. Since $k-2\ge8$, Proposition~\ref{prop:saddle-step} in the form
of Remark~\ref{rem:saddle-step}(2) applies; by Lemma~\ref{lem:wm-saddles}(a) its fixed point
is that of $\gamma_\iota$. As in the proof of Proposition~\ref{prop:regular-loops}, the
images of the local unstable curve under $\lfloor T_1/\varsigma\rfloor$ steps and of the
local stable curve under as many inverse steps converge in $C^2$ to the arcs of\/
$\Gamma^{\mu_\infty}_\iota$ over a neighbourhood of\/ $\mathsf I_\iota$; the needed points
are admissible by Remark~\ref{rem:saddle-step}(1). By Lemma~\ref{lem:wm-inner}(b) the maps
are exact with respect to $\hat p\,dy$ with a primitive on the annulus, so
Lemma~\ref{lem:splitting} applies with $c_1\ge c\varsigma$, $C_3\le C\varsigma$,
$\sup|g^{\mathrm{loop}}_\iota|\to0$ and $M_1\to1$; this contradicts the assumption. The
smoothness for a fixed $\eta$ follows from Proposition~\ref{prop:wm-graph}(b), from the
smoothness of $\hat p$ and from Proposition~\ref{prop:saddle-step}(b), since a fixed number
of steps is used.
\end{proof}

\subsection{The connections}\label{ss:wm-links}
Let $\mathsf C_{\mathrm{io}}$ be the open arc $(0,\frac12)$ if $\sigma=1$ and
$(\frac12,1)$ if $\sigma=-1$, and let $\mathsf C_{\mathrm{oi}}$ be the other arc between
$0$ and $\frac12$ modulo one.

\begin{lemma}[the limit connections]\label{lem:wm-link-limit}
For $\ell=\ell_0$ the level of\/ $\mathcal G_{\ell_0}$ which contains $O_{\mathrm{in}}$
contains $O_{\mathrm{out}}$, an orbit from $O_{\mathrm{in}}$ to $O_{\mathrm{out}}$ over
$\mathsf C_{\mathrm{io}}$ and an orbit from $O_{\mathrm{out}}$ to $O_{\mathrm{in}}$ over
$\mathsf C_{\mathrm{oi}}$; on both, $|p|<\mathsf d_{\ell_0}$ and $\sigma\dot y>0$. Let\/
$\mathsf I_{\mathrm{io}}\subset\mathsf C_{\mathrm{io}}$ and\/ $\mathsf
I_{\mathrm{oi}}\subset\mathsf C_{\mathrm{oi}}$ be compact intervals. For $\ell$ near
$\ell_0$ the unstable curve of $O_{\mathrm{in}}(\ell)$ and the stable curve of
$O_{\mathrm{out}}(\ell)$ contain graphs $p=p^u_{\mathrm{in}}$, $p=p^s_{\mathrm{out}}$ over\/
$\mathsf I_{\mathrm{io}}$, the unstable curve of $O_{\mathrm{out}}(\ell)$ and the stable
curve of $O_{\mathrm{in}}(\ell)$ contain graphs $p=p^u_{\mathrm{out}}$,
$p=p^s_{\mathrm{in}}$ over\/ $\mathsf I_{\mathrm{oi}}$, and at $\ell=\ell_0$
\[
 \partial_\ell\bigl(p^u_{\mathrm{in}}-p^s_{\mathrm{out}}\bigr)
 =-\frac{2|a_*|\mathsf d_{\ell_0}}{\partial_p\mathcal G_{\ell_0}},\qquad
 \partial_\ell\bigl(p^u_{\mathrm{out}}-p^s_{\mathrm{in}}\bigr)
 =\frac{2|a_*|\mathsf d_{\ell_0}}{\partial_p\mathcal G_{\ell_0}},
\]
where $\sign\partial_p\mathcal G_{\ell_0}=\sigma$ on the windows.
\end{lemma}

\begin{proof}
Since $\sign a_*=\sigma$, $\mathcal G_\ell(O_{\mathrm{in}})=-\frac23|a_*|\ell\mathsf
d_\ell+T_*U_0(0)$ and $\mathcal G_\ell(O_{\mathrm{out}})=\frac23|a_*|\ell\mathsf
d_\ell+T_*U_0(\frac12)$; by Lemma~\ref{lem:wm-potential}(b) and \eqref{eq:wm-l0} they are
equal for $\ell=\ell_0$, the common value being
$h_0=T_*(U_0(0)+U_0(\frac12))/2$. The function
$p\mapsto\sigma a_*(\ell_0p-\frac13c_*p^3)=|a_*|(\ell_0p-\frac13c_*p^3)$ increases on
$[-\mathsf d_{\ell_0},\mathsf d_{\ell_0}]$ from $-T_*\mathsf a_1$ to $T_*\mathsf a_1$,
and $\sigma(h_0-T_*U_0(y))$ ranges over $[-T_*\mathsf a_1,T_*\mathsf a_1]$, taking the value
$-\sigma T_*\mathsf a_1$ at $y=0$ and $\sigma T_*\mathsf a_1$ at $y=\frac12$. Hence for every
$y$ the equation $\mathcal G_{\ell_0}=h_0$ has exactly one solution with
$|p|\le\mathsf d_{\ell_0}$, equal to $-\sigma\mathsf d_{\ell_0}$ at $y=0$ and
$\sigma\mathsf d_{\ell_0}$ at $y=\frac12$, and at the other points
$\partial_p\mathcal G_{\ell_0}=a_*(\ell_0-c_*p^2)$ has the sign $\sigma$. This closed curve
consists of the two saddles and two orbits on which $\sigma\dot y>0$; over the arc
$\mathsf C_{\mathrm{io}}$ the orbit runs from $y=0$ to $y=\frac12$ if $\sigma=1$, and from
$y=1$ to $y=\frac12$ if $\sigma=-1$, that is, from $O_{\mathrm{in}}$ to $O_{\mathrm{out}}$
in both cases; similarly over $\mathsf C_{\mathrm{oi}}$. For $\ell$ near $\ell_0$ the
invariant curves are given over the windows by
$\mathcal G_\ell(y,p)=\mathcal G_\ell(O_\iota(\ell))$. Differentiating in $\ell$, the term
$\partial_\ell\mathcal G_\ell=a_*p$ cancels in the differences, and
$\frac d{d\ell}\mathcal G_\ell(O_\iota(\ell))=\partial_\ell\mathcal G_\ell(O_\iota(\ell))$
equals $-|a_*|\mathsf d_\ell$ for $\iota=\mathrm{in}$ and $|a_*|\mathsf d_\ell$ for
$\iota=\mathrm{out}$.
\end{proof}

We fix $\ell_\pm$ with $\ell_-<\ell_0<\ell_+$ and windows\/ $\mathsf I_{\mathrm{io}}$,
$\mathsf I_{\mathrm{oi}}$.

\begin{proposition}[the connections at the turning point]\label{prop:wm-links}
There are $\eta_1,\psi_1>0$ and $\epsilon_\ell>0$ such that for $0<\eta\le\eta_1$ and\/
$\Psi_1$ as above the following holds in the chart $(\mathrm C)$, in the coordinates
$(y,\hat p)$.
\begin{enumerate}[label=\textup{(\alph*)},leftmargin=*]
\item For $|\ell-\ell_0|\le\epsilon_\ell$ the unstable curve of the fixed point of
$\gamma_{\mathrm{in}}$ and the stable curve of the fixed point of $\gamma_{\mathrm{out}}$
contain graphs over\/ $\mathsf I_{\mathrm{io}}$, whose difference
$g^{\mathrm{io}}(y,\ell)$ satisfies $\sigma\,\partial_\ell g^{\mathrm{io}}<0$ and
$\sigma g^{\mathrm{io}}(y,\ell_0-\epsilon_\ell)>0>\sigma g^{\mathrm{io}}(y,\ell_0+
\epsilon_\ell)$. Hence the equation $g^{\mathrm{io}}(y,\ell)=0$ defines a function
$\ell=\mathsf L_{\mathrm{io}}(y)$ on\/ $\mathsf I_{\mathrm{io}}$ with values in
$(\ell_0-\epsilon_\ell,\ell_0+\epsilon_\ell)$. The same holds over\/
$\mathsf I_{\mathrm{oi}}$ for the unstable curve of $\gamma_{\mathrm{out}}$ and the stable
curve of $\gamma_{\mathrm{in}}$, with a function $g^{\mathrm{oi}}$,
$\sigma\,\partial_\ell g^{\mathrm{oi}}>0$, and a function\/ $\mathsf L_{\mathrm{oi}}$.
\item For a fixed $\eta$ the functions $g^{\mathrm{io}}$, $g^{\mathrm{oi}}$ are of class
$C^{k-3}$ in $y$, $\ell$ and the coefficients of\/ $\Psi_1$.
\item If $y\in\mathsf I_{\mathrm{io}}$ and\/ $\mathsf L_{\mathrm{io}}'(y)\ne0$, then the
intersection of the two inner arcs at the point over $y$ on the level
$\mathcal E_*+u^2\mathsf L_{\mathrm{io}}(y)$ is transversal in\/ $\mathcal M$. If there is
no point $(y,\ell)$ at which $g^{\mathrm{io}}=\partial_yg^{\mathrm{io}}=
\partial_y^2g^{\mathrm{io}}=0$, then such a point $y$ exists. The same holds for\/
$\mathsf I_{\mathrm{oi}}$, $g^{\mathrm{oi}}$ and\/ $\mathsf L_{\mathrm{oi}}$.
\end{enumerate}
\end{proposition}

\begin{proof}
(a) By Lemma~\ref{lem:wm-inner}(c) the maps $f_{\mathcal M}$, in the coordinates
$(y,\hat p)$, are $\id+u^2(X_\ell+o(1))$ in $C^{k-2}$ jointly in $(y,\hat p,\ell)$ as
$\eta,\psi_1\to0$, where $X_\ell$ is the field of\/ $\mathcal G_\ell$; the closed curve of
Lemma~\ref{lem:wm-link-limit} lies in $\mathcal A_{\mathsf r/2}$ by \eqref{eq:wm-r}. By
Proposition~\ref{prop:saddle-step}(c), (d), applied with the parameter $\ell$ and with
Remark~\ref{rem:saddle-step}(2) for $\psi_1$, the images of the local invariant curves of
the fixed points of Lemma~\ref{lem:wm-saddles}(b) under $\lfloor T_1/u^2\rfloor$ steps,
respectively inverse steps, converge to the corresponding arcs of the limit system over the
windows, in $C^1$ with respect to $(y,\ell)$; the number of steps does not depend on $\ell$
for a fixed $\eta$. By Lemma~\ref{lem:wm-link-limit}, $\sigma\,\partial_\ell(p^u_{\mathrm{in}}
-p^s_{\mathrm{out}})$ is negative and bounded away from zero on $\mathsf I_{\mathrm{io}}$ at
$\ell_0$, so we can choose $\epsilon_\ell$ such that
$[\ell_0-2\epsilon_\ell,\ell_0+2\epsilon_\ell]\subset[\ell_-,\ell_+]$, that is,
$\ell_-\le\ell_0-2\epsilon_\ell$ and $\ell_0+2\epsilon_\ell\le\ell_+$, and such that it is
negative on $[\ell_0-2\epsilon_\ell,\ell_0+2\epsilon_\ell]$; then the same holds for $g^{\mathrm{io}}$
for small $\eta,\psi_1$, and since $g^{\mathrm{io}}\to p^u_{\mathrm{in}}-p^s_{\mathrm{out}}$
uniformly and the latter vanishes at $\ell_0$, the inequalities at the ends follow. (b)
follows as in Proposition~\ref{prop:wm-loops}(a). (c) The intersection is transversal if and
only if $\partial_yg^{\mathrm{io}}\ne0$, and
$\partial_yg^{\mathrm{io}}+\partial_\ell g^{\mathrm{io}}\,\mathsf L_{\mathrm{io}}'=0$ on the
graph of\/ $\mathsf L_{\mathrm{io}}$. If\/ $\mathsf L_{\mathrm{io}}'$ vanished identically,
then $g^{\mathrm{io}}(y,\ell_1)=0$ for a constant $\ell_1$ and all
$y\in\mathsf I_{\mathrm{io}}$, and all these points would be triple zeros.
\end{proof}

\subsection{From the inner arcs to the invariant manifolds}\label{ss:wm-full}
The arcs of Propositions~\ref{prop:wm-loops} and~\ref{prop:wm-links} lie on the graph\/
$\mathcal M$. We now relate them to the invariant manifolds of the cycles in the level.
For a hyperbolic fixed point\/ $\mathsf V$ of the return map we denote by $W^u(\mathsf V)$
and $W^s(\mathsf V)$ its unstable and stable manifolds in the section. They are the traces
of the unstable and of the stable manifold of the cycle in its level, and they have the
dimension $l$ by Lemma~\ref{lem:wm-saddles}(c).

\begin{lemma}[inner and full manifolds]\label{lem:wm-full}
In the situation of Propositions~\textup{\ref{prop:wm-loops}} and\/
\textup{\ref{prop:wm-links}}, let\/ $\Gamma_u$ be an inner unstable arc of the fixed point
$\mathsf V_1$ and\/ $\Gamma_s$ an inner stable arc of the fixed point $\mathsf V_2$ \textup{(}$\mathsf V_1=\mathsf V_2$ for
the loops\textup{)}, written as graphs $\hat p=h_u(y)$, $\hat p=h_s(y)$ over a window, with
the splitting function $g=h_u-h_s$.
\begin{enumerate}[label=\textup{(\alph*)},leftmargin=*]
\item $\Gamma_u\subset W^u(\mathsf V_1)$ and\/ $\Gamma_s\subset W^s(\mathsf V_2)$; at every point $\mathsf V$ of\/
$\Gamma_u$, respectively $\Gamma_s$,
$T_{\mathsf V}W^u(\mathsf V_1)=T_{\mathsf V}\Gamma_u\oplus\mathsf E^u(\mathsf V)$, respectively
$T_{\mathsf V}W^s(\mathsf V_2)=T_{\mathsf V}\Gamma_s\oplus\mathsf E^s(\mathsf V)$.
\item If\/ $g(y_0)=0$ and $g'(y_0)\ne0$, then $W^u(\mathsf V_1)$ and $W^s(\mathsf V_2)$ are transversal at
the corresponding point of the section, and the orbit through it is a connection
\textup{(}a homoclinic orbit if $\mathsf V_1=\mathsf V_2$\textup{)} transverse in the level.
\item If\/ $g(y_0)=g'(y_0)=0$, then the tangent spaces of $W^u(\mathsf V_1)$ and $W^s(\mathsf V_2)$ at
the corresponding point have exactly one common line, the tangent line of the inner arcs.
\item If\/ $g(y_0)=g'(y_0)=g''(y_0)=0$, then the curves $c_u(t)$, $c_s(t)$ of the section
which correspond to the points $(y_0+t,h_u(y_0+t))$ and $(y_0+t,h_s(y_0+t))$ of\/
$\mathcal M$ are curves of class $C^3$ on $W^u(\mathsf V_1)$ and $W^s(\mathsf V_2)$ with $c_u(0)=c_s(0)$,
$|c_u(t)-c_s(t)|\le C|t|^3$ and $c_u'(0)\ne0$, and the tangent spaces of $W^u(\mathsf V_1)$ and
$W^s(\mathsf V_2)$ at $c_u(0)$ intersect exactly in the line of $c_u'(0)$. These are the hypotheses
of Lemma~\textup{\ref{lem:inner-full}}.
\end{enumerate}
\end{lemma}

\begin{proof}
(a) We consider the stable arc; the unstable one is treated in the same way with the
inverse map. A point $\mathsf V\in\Gamma_s$ has the forward orbit under $f_{\mathcal M}$ in\/
$\mathcal M\cap\mathcal U_\varkappa$, tending to $\mathsf V_2$. By
Proposition~\ref{prop:wm-graph}(a) this is its forward orbit under\/ $\mathcal P$, so
$\mathsf V\in W^s(\mathsf V_2)$ and $T_{\mathsf V}\Gamma_s\subset T_{\mathsf V}W^s(\mathsf V_2)$. Let $\Delta\in\mathsf E^s(\mathsf V)$ and let
$\Delta_i=D\mathcal P^i(\mathsf V)\Delta$, which tend to zero by Lemma~\ref{lem:wm-fibres}(a). The
points $\mathcal P^i(\mathsf V)$ lie on the local stable manifold $W^s_{\mathrm{loc}}$ of $\mathsf V_2$ for
$i\ge i_0$. The derivative of\/ $\mathcal P$ induces maps of the
quotients $T_{\mathcal P^i(\mathsf V)}/T_{\mathcal P^i(\mathsf V)}W^s_{\mathrm{loc}}$, which are close to
the map induced by $D\mathcal P(\mathsf V_2)$ on the quotient by its stable subspace; the latter is
expanding in a suitable norm, because all the eigenvalues of\/ $D\mathcal P(\mathsf V_2)$ on the
unstable subspace lie outside the unit circle. Hence the classes of $\Delta_i$ grow
geometrically unless they vanish; since $\Delta_i\to0$, they vanish, that is,
$\Delta_{i_0}\in T W^s_{\mathrm{loc}}$, and $\Delta=D\mathcal P^{-i_0}\Delta_{i_0}\in
T_{\mathsf V}W^s(\mathsf V_2)$ by the invariance of $W^s(\mathsf V_2)$. Thus $T_{\mathsf V}\Gamma_s\oplus\mathsf E^s(\mathsf V)\subset
T_{\mathsf V}W^s(\mathsf V_2)$; the sum is direct by Lemma~\ref{lem:wm-fibres}(c), and both sides have the
dimension $l$.

(b), (c) At the point $\mathsf V$ of intersection the tangent spaces of the two inner arcs lie in
$T_{\mathsf V}\mathcal M$, and $T_{\mathsf V}\mathcal M\oplus\mathsf E^u(\mathsf V)\oplus\mathsf E^s(\mathsf V)$ is the tangent
space of the section by Lemma~\ref{lem:wm-fibres}(c). By (a) and
Lemma~\ref{lem:complementary} the intersection of $T_{\mathsf V}W^u(\mathsf V_1)$ and $T_{\mathsf V}W^s(\mathsf V_2)$ equals
the intersection of the tangent lines of the two arcs, which is zero if $g'(y_0)\ne0$ and is
the common tangent line if $g'(y_0)=0$. A transversal intersection on the section of the
level gives a transversal intersection of the manifolds of the cycles in the level along the
orbit, since both contain the direction of the flow and the section is transversal to it.

(d) The map from $(y,\hat p)$ to the section is of class $C^{k-1}$, and $h_u,h_s$ are of
class $C^{k-3}$, hence of class $C^3$, for the fixed $\eta$; by (a) the curves lie on the two manifolds.
By the Taylor formula $|g(y_0+t)|\le C|t|^3$, hence $|c_u(t)-c_s(t)|\le C|t|^3$. The
derivative $c_u'(0)$ is the image of the nonzero vector $(1,h_u'(y_0))$ under an injective
linear map. The last statement is (c).
\end{proof}

\subsection{Summary}\label{ss:wm-summary}
We collect what is used in Section~\ref{sec:wall-correction}. The numbers $\ell_\pm$ and the
windows\/ $\mathsf I_{\mathrm{io}}$, $\mathsf I_{\mathrm{oi}}$ are fixed as in
Section~\ref{ss:wm-links}, and\/ $\mathsf I_\iota$ are the windows of
Lemma~\ref{lem:wm-loop-limit}.

\begin{proposition}[the turning point]\label{prop:wm-summary}
Let all the signs be $-1$ and let the tolerance satisfy \eqref{eq:wm-tolerance}. There are
$\tau_1>0$, $\eta_1>0$, $\psi_1>0$ and $\epsilon_\ell>0$, depending on the data of the
model, on $\ell_\pm$, the windows and the finite set\/ $\mathsf S$, such that for
$0<\eta\le\eta_1$ and every correction\/ $\Psi=\eta\Psi_1$ with the spectrum in\/ $\mathsf
S$ and the coefficients of\/ $\Psi_1$ at most $\psi_1$ the following holds for
$\sigma=\pm1$.
\begin{enumerate}[label=\textup{(\alph*)},leftmargin=*]
\item \emph{Cycles.} For $\mathcal E\in[\mathcal E_*+\ell_-\eta^{2/3},\mathcal
E_*+\tau_1^2]$ there are two cycles $\gamma^\sigma_{\mathrm{in}}(\mathcal E)$ and
$\gamma^\sigma_{\mathrm{out}}(\mathcal E)$ of the level $\mathcal E$, the cycles
$\gamma_\iota$ of Proposition~\textup{\ref{prop:wm-cycles}}. They are simple, have the
winding $(\sigma,0)$ and are hyperbolic in their levels; each of them forms an analytic
family parametrized by the level, with the twist \eqref{eq:wm-twist}. For every
$\tau_0\in(0,\tau_1)$, if $\eta_1$ and $\psi_1$ are small enough, depending on $\tau_0$,
the cycles of the levels $\mathcal E\ge\mathcal E_*+\tau_0^2$ are the regular cycles
$\gamma^\sigma(e)$ of Proposition~\textup{\ref{prop:wall-regular}} with $e<e_*$,
respectively $e>e_*$, and $\mathcal E_0(e)=\mathcal E$.
\item \emph{Loops.} Each of these cycles has an inner chart of dimension two: the graph\/
$\mathcal M$ of Proposition~\textup{\ref{prop:wm-graph}} in the chart
$(\mathrm T_\iota)$, the coordinates $(y,\hat p)$ of Lemma~\textup{\ref{lem:wm-inner}}, the
window\/ $\mathsf I_\iota$, which does not depend on the level, and the splitting function
$g^{\mathrm{loop}}_\iota$ of Proposition~\textup{\ref{prop:wm-loops}}. For a fixed $\eta$
this function is of class $C^3$ in the abscissa $y$, the level and the coefficients of\/
$\Psi_1$. It has a zero, and if it has no zero in\/ $\mathsf I_\iota$ at which its first
two derivatives vanish, it has a simple zero.
\item \emph{Connections.} There are two inner charts of dimension two in the chart
$(\mathrm C)$, with the levels $\mathcal E=\mathcal E_*+u^2\ell$,
$|\ell-\ell_0|\le\epsilon_\ell$, where $\ell_0\in(\ell_-,\ell_+)$ is given by
\eqref{eq:wm-l0}: one with the unstable arc of $\gamma^\sigma_{\mathrm{in}}(\mathcal E)$ and
the stable arc of $\gamma^\sigma_{\mathrm{out}}(\mathcal E)$ over\/
$\mathsf I_{\mathrm{io}}$, and one with the roles exchanged over\/
$\mathsf I_{\mathrm{oi}}$. Their splitting functions $g^{\mathrm{io}}$, $g^{\mathrm{oi}}$
are of class $C^3$ in $(y,\mathcal E)$ and the coefficients of\/ $\Psi_1$ for a fixed
$\eta$, satisfy $\partial_{\mathcal E}g^{\mathrm{io}}\ne0$,
$\partial_{\mathcal E}g^{\mathrm{oi}}\ne0$, and have opposite signs at the two ends of the
interval of the levels, for every $y$; the functions\/ $\mathsf L_{\mathrm{io}}$,
$\mathsf L_{\mathrm{oi}}$ of the level of the meeting and the conclusion of
Proposition~\textup{\ref{prop:wm-links}(c)} hold.
\item \emph{Passage to the full manifolds.} For all these inner charts the conclusions of
Lemma~\textup{\ref{lem:wm-full}} hold: a simple zero of the splitting function, or a point
of the graph of\/ $\mathsf L_{\mathrm{io}}$ or $\mathsf L_{\mathrm{oi}}$ with a nonzero
derivative, gives an orbit transverse in the level; at a zero with a vanishing derivative
the traces of the two manifolds have exactly one common tangent line, tangent to the inner
arcs; and at a triple zero the hypotheses of Lemma~\textup{\ref{lem:inner-full}} hold.
Each inner arc is the image of an arc of a local invariant manifold of the cycle under a
number of steps of the return map which is bounded for a fixed $\eta$.
\item On all the cycles above, on the past half-orbits of the points of the unstable inner
arcs and on the future half-orbits of the points of the stable ones, $\sigma\dot x>0$ at all
times.
\end{enumerate}
\end{proposition}

\begin{proof}
We choose $\ell_\pm$ and the windows, then $\epsilon_\ell$ by
Proposition~\ref{prop:wm-links}, and then $\tau_1,\eta_1,\psi_1$ so small that
Lemmas~\ref{lem:wm-expansions}, \ref{lem:wm-saddles}, Propositions~\ref{prop:wm-graph},
\ref{prop:wm-cycles}, \ref{prop:wm-loops}, \ref{prop:wm-links} and
Lemma~\ref{lem:wm-fibres} hold; the condition $\theta_1\le\theta_*$ holds if
$\tau_1,\eta_1,\psi_1$ are small. (a) is Proposition~\ref{prop:wm-cycles} and
Lemma~\ref{lem:wm-saddles}; the analyticity in the level holds because the fixed points are
analytic in $(\tau,\beta)$ and $\tau=\sqrt{\mathcal E-\mathcal E_*}$ is analytic for
$\mathcal E>\mathcal E_*$. (b) is Proposition~\ref{prop:wm-loops}, with $k-3\ge3$. (c) is
Proposition~\ref{prop:wm-links}, with $\partial_{\mathcal E}=u^{-2}\partial_\ell$. (d) is
Lemma~\ref{lem:wm-full}; the last statement holds because the arcs were obtained from the
local curves by $\lfloor T_1/\varsigma\rfloor$ steps, and the local invariant curves of the
fixed point of $f_{\mathcal M}$ lie in the local invariant manifolds of the fixed point of\/
$\mathcal P$ by Lemma~\ref{lem:wm-full}(a). (e) All these half-orbits cross the section
$\{x=0\}$ at points of the domains of the charts, where $e=\mathcal E-\frac12J\cdot DJ$ is
close to $e_*>0$ and the return map is defined on turns with $\sigma\dot x>0$.
\end{proof}

\section{The wall model near the old saddle}\label{sec:wall-long}

In this section we continue the family of the rotations of the model \eqref{eq:wall-H} to
small values of the energy $e$ of the pendulum, and we find the cycle $C_s^\sigma$ near the old
saddle and its connections with the last rotation $P^\sigma$. Thus we prove item (iii) of
Theorem~\ref{thm:wall} and, for the rotations near the old saddle, the part of item (i)
which precedes the choice of the correction: the cycles, their hyperbolicity and twist, and
windows in which their invariant manifolds meet. The plan follows
Section~\ref{sec:longpass}, with one essential difference. For one junior pair the
homoclinic orbits were minimizing chains, and the connections with $C_s$ were obtained by a
comparison of traces at a strength adapted to the exponentially small twist. For $l\ge2$
junior pairs we study the return map directly. Its generating function in mixed variables
has an exponentially small curvature $\alpha_r$ in the direction of the first junior angle,
while the strength of the potential $Z$ enters with a factor $\epsilon$. We use one rescaled
chart, valid for all values of the ratio $\sqrt{\epsilon/\alpha_r}$, find in it an invariant
graph of codimension two, and show that the return map restricted to this graph is a small
step whose limit is the field of a product of $l-1$ pendulums; the windows are then given by
Proposition~\ref{prop:window}. The connections with $C_s$ are obtained at the fixed ratio
$\epsilon=\epsilon_w$, by a contraction for the links with a free duration. Throughout the
section $\Psi=0$, except in Proposition~\ref{prop:wl-facts}(c).

\subsection{Standing assumptions and coordinates}\label{ss:wl-coordinates}
Let $l\ge2$, a vector of signs $s$, numbers $0<b_-<b_+<\frac18$ and $\kappa\in(0,1]$ be
given, and let the data $A,d,G,b,V$ satisfy \ref{B1} and \ref{B2}, where the tolerance
satisfies $\tau_w\le\tau_{\mathrm a}$. Here $\tau_{\mathrm a}\le\frac1{10}b_-^2$ is a positive number which
depends only on $l,s,b_\pm,\kappa$; it is decreased finitely many times below
(Lemmas~\ref{lem:wl-W}, \ref{lem:wl-free}(d), \ref{lem:wl-limit-field} and the condition
\ref{X3disc} in Section~\ref{ss:wl-windows}), and a further decrease, to a number
$\tau_{\mathrm b}$, is made in Section~\ref{ss:wl-centre} after the choice of the ratio $\epsilon_w$.
As in Section~\ref{sec:wall}, numbers which depend only on $l$, $s$, $b_\pm$ and $\kappa$
are called \emph{absolute}; numbers which depend in addition on the data $A,d,G,b,V$, and on
the size $\mathsf a$ of the sections introduced below, are called \emph{node constants}.
Unless stated otherwise, the letters $C$, $C_k$ denote node constants, and $O(\cdot)$ is
taken with a node constant; a bound with an absolute constant is called absolute. We denote
by $\mathfrak K$ the compact set of the pairs $(G,b)$ with $b_-\le b_1\le b_+$,
$|b_\perp|\le\tau_{\mathrm a}$, $\|G-\diag(s)\|\le\tau_{\mathrm a}$; the \emph{normalized data} $(G,b)$ of every
model under consideration lie in $\mathfrak K$, and absolute bounds are obtained from the
compactness of\/ $\mathfrak K$. We fix the integer $K_0=30$: all the estimates with node
constants below hold with the derivatives of orders at most $K_0$ in the indicated
variables, unless a smaller order is stated.

\emph{Reflection.} The map $(x,I,z,J)\mapsto(-x,-I,-z,-J)$ transforms the Hamiltonian
\eqref{eq:wall-H} with $\Psi=0$ into the Hamiltonian of the same form with $V(-x)$ in place
of $V(x)$; the vector $b$, the matrix $G$ and the function $Z$, which is even, do not change,
and $V(-x)$ satisfies \ref{B2}. The map transforms the rotations with $\sigma=-1$ into
rotations with $\sigma=1$. Hence it suffices to consider $\sigma=1$, which we do until
Section~\ref{ss:wl-summary}; the data then include the possibly reflected profile. Note that
$b_1>0$ by \ref{B1}.

\emph{Variables of the long passage.} Let $X\in\R$ be the lift of the angle $x$, and let
$r>0$ be a parameter. We put
\[
 v=\dot X=A\,(I+b\cdot J),\qquad y=z-bX,\qquad J=\frac rd\,p,\qquad
 \epsilon=\frac{d\eta}{r^2},\qquad h=\sqrt\epsilon .
\]
Then $I\,dx+J\cdot dz=\frac vA\,dX+\frac rd\,p\cdot dy$ and
\begin{equation}\label{eq:wl-H}
 \mathsf H=\frac{v^2}{2A}+V(X)+\frac{r^2}d\Bigl(\mathsf K_G(p)+\epsilon\,Z(y+bX)\Bigr),
 \qquad\mathsf K_G(p)=\tfrac12\,p\cdot Gp,\qquad g:=\frac{d\,\mathsf H}{r^2} .
\end{equation}
The equations of motion are
\begin{equation}\label{eq:wl-system}
 \dot X=v,\qquad\dot v=-AV'(X)-\frac{Ar^2\epsilon}d\,b\cdot\nabla Z(y+bX),\qquad
 \dot y=rGp,\qquad\dot p=-r\epsilon\,\nabla Z(y+bX).
\end{equation}
They are invariant under the shifts $y\mapsto y+k$, $k\in\Z^l$, and under
$(X,y)\mapsto(X+1,y-b)$: when the lift of $X$ is decreased by one, $b$ is added to $y$. In
the units of Theorem~\ref{thm:wall} the momenta of the junior pairs are
$\sqrt{d/\eta}\,J=p/\sqrt\epsilon$. We put
\[
 \lambda_s=\sqrt{-AV''(0)},\qquad-AV'(X)=\lambda_s^2X+\mathsf N(X),\qquad
 \varrho_r=\frac r{\lambda_s},
\]
where $\mathsf N$ is analytic and vanishes at the origin to the second order. The
\emph{slow Hamiltonian} of strength $\epsilon$ is
\[
 \mathsf K_\epsilon(y,p)=\mathsf K_G(p)+\epsilon\,Z(y)\qquad\text{on }\R^l\times\R^l,
\]
with the equations $y'=Gp$, $p'=-\epsilon\nabla Z(y)$ in the slow time $t'=rt$; its flow is
denoted by $\varphi^{t'}_\epsilon$. The point
\[
 p^\circ=-G^{-1}b,\qquad\mathsf K_G(p^\circ)=g_0:=\tfrac12\,b\cdot G^{-1}b ,
\]
plays the role of the point $p_*$ of Section~\ref{sec:longpass}. By Lemma~\ref{lem:wall-k},
$g_0=\frac12d\,\mathsf k$ has the sign $s_1$ and $\frac14b_-^2\le|g_0|\le b_+^2$; moreover
$|p^\circ|\le(1+2\tau_{\mathrm a})(\frac18+\tau_{\mathrm a})<\frac14$. We shall always assume
\[
 0\le\epsilon\le\epsilon_0:=\frac1{100\,l},
\]
so that the slow flow changes $p$ by at most $\frac1{10}$ during a slow time $\frac54$,
because $|\nabla Z|\le2\pi l$.

Let $\mathsf a>0$ be a small number. The sections $\Sigma_-=\{X=-\mathsf a\}$ and
$\Sigma_+=\{X=\mathsf a\}$, considered modulo the shifts of the lift, cut an orbit with
$v>0$ into \emph{inner passages}, from $\Sigma_-$ to $\Sigma_+$, and \emph{outer passages},
from $\Sigma_+$ to the next copy of $\Sigma_-$ \textup{(}Figure~\ref{fig:long-rotation}(a)\textup{)}. On a level $g$ and for $v>0$ the pair
$(y,p)$ is a system of coordinates on each section, and the restriction of the symplectic
form is $\frac rd\,dp\wedge dy$, summed over the components.

\input{figures/fig-long-rotation}

\subsection{An inner passage in a given time}\label{ss:wl-bvp}
We fix $\nu_s=\lambda_s/2$ and, for $\mathsf T>0$, the weight
\[
 \chi_{\mathsf T}(t)=\mathsf a\,\bigl(e^{-\nu_st}+e^{-\nu_s(\mathsf T-t)}\bigr)+r^2,\qquad
 0\le t\le\mathsf T .
\]

\begin{lemma}[passage in a given time]\label{lem:wl-bvp}
There is $\mathsf a_0>0$, and for every $\mathsf a\in(0,\mathsf a_0]$ there are $r_*>0$ and
constants $C_k$, such that the following holds for $0<r\le r_*$, $0\le\epsilon\le\epsilon_0$,
$\frac34\le L\le\frac54$, $y_0\in\R^l$ and\/ $|p_0|\le1$. Let $\mathsf T=L/r$.
\begin{enumerate}[label=\textup{(\alph*)},leftmargin=*]
\item The system \eqref{eq:wl-system} has exactly one solution on $[0,\mathsf T]$ with
\[
 X(0)=-\mathsf a,\qquad X(\mathsf T)=\mathsf a,\qquad y(0)=y_0,\quad p(0)=p_0,\qquad
 \sup|X|\le6\mathsf a .
\]
It satisfies $|X(t)|<\mathsf a$ for $0<t<\mathsf T$, and $|X|+|v|\le C_0\,\chi_{\mathsf T}$.
\item The solution depends analytically on $(y_0,p_0,L,\epsilon)$ and on $r$. The
derivatives of $X$ and $v$, as functions of $t/\mathsf T$, of orders at most $k$ with
respect to $y_0,p_0,L,\epsilon$ and the operator $r\partial_r$ are bounded by
$C_k\chi_{\mathsf T}$, and those of $y$ and $p$ by $C_k$.
\item $v(0)$ and $v(\mathsf T)$ are equal to
$\lambda_s\mathsf a\coth(\frac12\lambda_s\mathsf T)+O(\mathsf a^2+r^2)$; in particular they
are greater than $\frac12\lambda_s\mathsf a$.
\item Let $(y^\flat,p^\flat)(t')=\varphi^{t'}_\epsilon(y_0,p_0)$. Then, with the derivatives
of\/ \textup{(b)},
\[
 y(t'/r)-y^\flat(t')=O(r),\qquad p(t'/r)-p^\flat(t')=O(\epsilon r)\qquad(0\le t'\le L),
\]
and the value of $g$ on the solution is $\mathsf K_\epsilon(y_0,p_0)+O(r)$.
\end{enumerate}
\end{lemma}

\begin{proof}
The proof of Lemma~\ref{lem:bvp} applies, with the vectors $y,p$ in place of the scalars
and $\epsilon$ in place of $\delta$; we indicate the only changes. In (a), for a continuous
$X$ with $|X|\le6\mathsf a$ the solution $(y,p)$ of the last two equations of
\eqref{eq:wl-system} satisfies $|p-p_0|\le\frac1{10}$ by the choice of $\epsilon_0$, and it
depends on $X$ in a Lipschitz way, $\sup(|y_1-y_2|+|p_1-p_2|)\le C\epsilon\sup|X_1-X_2|$, by
Gronwall's inequality on the slow time interval $[0,L]$. The force in the equation for $X$ is
$Ar^2\epsilon\,d^{-1}b\cdot\nabla Z(y+bX)=O(r^2)$, and its dependence on $X$ through $(y,p)$
contributes to the Lipschitz constant of the fixed point map, in the norm $\sup|X|/\chi_{\mathsf
T}$, at most $Cr^2\sup\chi_{\mathsf T}/\inf\chi_{\mathsf T}\le C(2\mathsf a+r^2)$. With these
bounds the contraction argument, the bounds in the weight $\chi_{\mathsf T}$, the uniqueness
in the set $\sup|X|\le6\mathsf a$ and the maximum principle argument showing $|X|<\mathsf a$
inside are those of Lemma~\ref{lem:bvp}(a); (b) and (c) are proved as there.

(d) In the slow time the last two equations of \eqref{eq:wl-system} are the equations of
$\varphi_\epsilon$ with $\nabla Z(y)$ replaced by $\nabla Z(y+bX)$. The difference of the
right-hand sides is bounded by $C\epsilon|X|$, and
$\int_0^L|X(t'/r)|\,dt'=r\int_0^{\mathsf T}|X|\,dt\le Cr\int_0^{\mathsf T}\chi_{\mathsf T}\,dt=O(r)$;
Gronwall's inequality gives the bounds, with the factor $\epsilon$ for $p$, and the bounds for
the derivatives follow in the same way from (b). For $t$ in the middle third of
$[0,\mathsf T]$ we have $\chi_{\mathsf T}\le2r^2$ if $r_*$ is small, hence
$\frac{v^2}{2A}+V(X)=O(r^4)$ and $Z(y+bX)-Z(y)=O(r^2)$ there; so $g$ is equal to
$\mathsf K_\epsilon(y(t),p(t))+O(r^2)$, and $\mathsf K_\epsilon(y(t),p(t))$ differs from
$\mathsf K_\epsilon(y_0,p_0)$, its value along $\varphi_\epsilon$, by $O(r)$.
\end{proof}

On an outer passage $X$ increases from $\mathsf a$ to $1-\mathsf a$. If\/ $|g|\le1$ and
$|p|\le2$, then on the level $r^2g/d$ we have $\frac{v^2}{2A}\ge-V(X)-Cr^2\ge c_{\mathsf a}>0$
there, because $V<0$ outside the integers. Hence the outer passage takes a time which is
bounded and bounded away from zero, and the map
\[
 \mathcal O_g:(y,p)\longmapsto\bigl(y+r\,\mathsf o_1,\ p+r\epsilon\,\mathsf o_2\bigr)
\]
from $\Sigma_+$ to the next copy of $\Sigma_-$ along the level $g$ is defined, with functions
$\mathsf o_1,\mathsf o_2$ which are analytic in $(y,p,g,\epsilon)$ and in $r$ up to $r=0$ and
are bounded together with their derivatives. After the outer passage we decrease the lift of
$X$ by one, which adds $b$ to $y$. We fix once and for all a number
$\mathsf a\le\min(\mathsf a_0,\rho_1',\frac18)$, where $\rho_1'$ is the node constant of
Lemma~\ref{lem:wl-centre}(c) below, which does not depend on $\mathsf a$; then the fibres of
that lemma reach the sections. All the node constants introduced below depend on this
choice.

\subsection{The long rotations}\label{ss:wl-cycles}
Consider an inner passage as in Lemma~\ref{lem:wl-bvp}, followed by the outer passage along
its level and the change of the lift. Let $(y_1,p_1)$ be the end point on $\Sigma_-$ and
\[
 \mathsf F_1=y_1-y_0,\qquad\mathsf F_2=\frac{p_1-p_0}\epsilon ,
\]
which are functions of $(y_0,p_0,L)$ and of the parameters $r,\epsilon$; the second one is
defined also for $\epsilon=0$, because $p_1-p_0$ is the integral of $-r\epsilon\nabla Z$. The
slow analogues are
\[
 \mathsf F^\flat_1=b+y^\flat(L)-y_0,\qquad\mathsf F^\flat_2=\frac{p^\flat(L)-p_0}\epsilon,\qquad
 (y^\flat,p^\flat)(L)=\varphi^L_\epsilon(y_0,p_0).
\]

\begin{lemma}[closing functions]\label{lem:wl-closing}
\begin{enumerate}[label=\textup{(\alph*)},leftmargin=*]
\item With the derivatives in $(y_0,p_0,L,\epsilon)$ and $r\partial_r$,
\[
 \mathsf F_1-\mathsf F^\flat_1=O(r),\qquad\mathsf F_2-\mathsf F^\flat_2=O(r),\qquad
 g-\mathsf K_\epsilon(y_0,p_0)=O(r).
\]
\item The functions $\mathsf F^\flat_1,\mathsf F^\flat_2$ are analytic in
$(y_0,p_0,L,\epsilon)$ and in the normalized data $(G,b)$ up to $\epsilon=0$, and with
absolute constants
\[
 \mathsf F^\flat_1=b+LG\,p_0+O(\epsilon),\qquad
 \mathsf F^\flat_2=-\int_0^L\nabla Z(y_0+t'Gp_0)\,dt'+O(\epsilon).
\]
\end{enumerate}
\end{lemma}

\begin{proof}
(a) By Lemma~\ref{lem:wl-bvp}(d), $y$ and $p$ at the end of the inner passage differ from
$y^\flat(L)$ and $p^\flat(L)$ by $O(r)$ and $O(\epsilon r)$; the outer map contributes $O(r)$
to $y$ and $O(\epsilon r)$ to $p$, and the change of the lift adds $b$ to $y$. Dividing the
difference of the momenta by $\epsilon$ we obtain the second bound; the bound for its
derivatives with respect to $\epsilon$ follows because the difference is an analytic function
of $\epsilon$ which is $O(\epsilon r)$ with the derivatives. The bound for $g$ is
Lemma~\ref{lem:wl-bvp}(d). (b) The slow flow is analytic, and
$y^\flat(t')=y_0+t'Gp_0+O(\epsilon)$, $p^\flat(L)-p_0=-\epsilon\int_0^L\nabla Z(y^\flat)\,dt'$.
\end{proof}

For $y\in\R^l$ let
\[
 W(y)=\int_0^1Z(y+tb)\,dt,\qquad\mathsf c_i=\frac{\sin(\pi b_i)}{\pi b_i}
 \quad(\mathsf c_i=1\text{ if }b_i=0),
\]
and let $y^\circ\in\R^l$ be the point with $y^\circ_1=-\frac12b_1$ and
$y^\circ_i=-\frac12b_i+z_{*i}$ for $i\ge2$, where $z_*$ is the point of
Section~\ref{ss:wall-statement}, $\cos(2\pi z_{*i})=s_i$. We write $\omega=b_\perp/b_1$ and
\[
 \mathcal W(q,\theta)=W(q,\theta+\omega q),\qquad q\in\R,\ \theta\in\T^{l-1} .
\]

\begin{lemma}[the averaged potential]\label{lem:wl-W}
\begin{enumerate}[label=\textup{(\alph*)},leftmargin=*]
\item $W(y)=\sum_iw_i\mathsf c_i\cos\bigl(2\pi(y_i+\frac12b_i)\bigr)$, where
$0.97\le\mathsf c_i\le1$. The point $y^\circ$ is a critical point of $W$, the only one in the
ball of radius $\frac18$ about it, and
$\nabla^2W(y^\circ)=-4\pi^2\diag(\kappa^2\mathsf c_1,s_2\mathsf c_2,\dots,s_l\mathsf c_l)$.
Thus the first harmonic has its maximum at $y^\circ$, and the $i$-th one, $i\ge2$, its
maximum if $s_i=1$ and its minimum if $s_i=-1$.
\item If\/ $\tau_{\mathrm a}\le b_-\kappa^2/(4l)$, then for every $\theta\in\T^{l-1}$ the function
$q\mapsto\mathcal W(q,\theta)$ has exactly one critical point $q_*(\theta)$ in the interval
$|q+\frac12b_1|\le\frac18$; it is a maximum, $\partial_q^2\mathcal W(q_*(\theta),\theta)\le
-2\pi^2\kappa^2$, and $q_*$ is analytic. The function
$\mathcal W_*(\theta)=\mathcal W(q_*(\theta),\theta)$ satisfies
$\nabla\mathcal W_*(\theta)=\partial_\theta\mathcal W(q_*(\theta),\theta)$, and the point
$\theta^\circ=y^\circ_\perp-\omega y^\circ_1$ is its critical point, with
$q_*(\theta^\circ)=y^\circ_1$.
\end{enumerate}
\end{lemma}

\begin{proof}
(a) $\int_0^1\cos(2\pi(y_i+tb_i))\,dt=\mathsf c_i\cos(2\pi(y_i+\frac12b_i))$, and
$|b_i|<\frac18$ gives the bound for $\mathsf c_i$. The critical points of $W$ are the points
with $y_i+\frac12b_i\in\frac12\Z$ for all $i$, and they are at the distance at least
$\frac12$ from each other; the Hessian is computed directly.

(b) We have $|\omega|\le\tau_{\mathrm a}/b_-\le\kappa^2/(4l)$ and
\[
 \partial_q\mathcal W=-2\pi\kappa^2\mathsf c_1\sin\bigl(2\pi(q+\tfrac12b_1)\bigr)
 -2\pi\sum_{i\ge2}\mathsf c_i\,\omega_i\sin\bigl(2\pi(\theta_i+\omega_iq+\tfrac12b_i)\bigr).
\]
The sum is bounded by $2\pi l|\omega|\le\frac\pi2\kappa^2$, and its derivative in $q$ by
$4\pi^2l|\omega|^2\le\frac{\pi^2}4\kappa^2$. On the interval $|q+\frac12b_1|\le\frac18$ the
first term has the derivative at most $-4\pi^2\kappa^2\cdot0.97\cos\frac\pi4<-2.7\pi^2\kappa^2$,
and at the ends of the interval it is equal to $\mp2\pi\kappa^2\mathsf c_1\sin\frac\pi4$, of
absolute value greater than $1.3\pi\kappa^2$. Hence $\partial_q\mathcal W$ is decreasing on
the interval, with the derivative at most $-2\pi^2\kappa^2$, and changes its sign there. The
formula for $\nabla\mathcal W_*$ follows from $\partial_q\mathcal W(q_*(\theta),\theta)=0$. At
the point $(y^\circ_1,\theta^\circ)$ both partial derivatives of $\mathcal W$ vanish, because
$\partial_q\mathcal W=\partial_1W+\omega\cdot\partial_\perp W$ and
$\partial_\theta\mathcal W=\partial_\perp W$ at $y=(q,\theta+\omega q)$; hence
$q_*(\theta^\circ)=y^\circ_1$ by the uniqueness, and $\nabla\mathcal W_*(\theta^\circ)=0$.
\end{proof}

We assume $\tau_{\mathrm a}\le b_-\kappa^2/(4l)$ from now on. With $Gp_0=-b/L$ the integral in
Lemma~\ref{lem:wl-closing}(b) is
$\int_0^L\nabla Z(y_0-t'b/L)\,dt'=L\,\nabla W(y_0-b)$.

\begin{proposition}[long rotations]\label{prop:wl-cycles}
There are absolute numbers $\epsilon_1\in(0,\epsilon_0]$ and $\rho_c>0$, with
$\epsilon_1\le\frac14b_-\rho_c$, and a node constant $r_1\in(0,r_*]$, where $r_*$ is the number
of Lemma~\textup{\ref{lem:wl-bvp}}, such that the following holds for
$0\le\epsilon\le\epsilon_1$ and $\frac34\le L\le\frac54$.
\begin{enumerate}[label=\textup{(\alph*)},leftmargin=*]
\item The slow equations $\mathsf F^\flat_1=0$, $\mathsf F^\flat_2=0$ have exactly one
solution $(y_0,p_0)=(y^\flat_0,p^\flat_0)(L,\epsilon)$ with $|y_0-y^\circ-b|\le\rho_c$
\textup{(}modulo $\Z^l$\textup{)} and $|p_0-p^\circ/L|\le\rho_c$; it is analytic in
$(L,\epsilon)$ and in $(G,b)\in\mathfrak K$. For $0<r\le r_1$ the equations $\mathsf F_1=0$,
$\mathsf F_2=0$ have exactly one solution in the same set; it is analytic in $(L,\epsilon)$ and
in $r$, and it differs from the slow one by $O(r)$, with the derivatives in $(L,\epsilon)$ and
$r\partial_r$. The value of $g$ at it is
\[
 g_{\mathrm{cyc}}(L)=\frac{g_0}{L^2}+O(\epsilon)+O(r),\qquad
 \partial_Lg_{\mathrm{cyc}}(L)=-\frac{2g_0}{L^3}+O(\epsilon)+O(r),
\]
where the terms $O(\epsilon)$ are absolute, and $\partial_\epsilon g_{\mathrm{cyc}}$ is
bounded.
\item Let $\epsilon>0$ and $0<r\le r_1$. The orbit which corresponds to the solution with
$L=1$ is a simple cycle $P_r$ with the winding $(1,0)$. It crosses $\Sigma_-$ once in a period,
and its period is $\mathcal T_P=1/r+\mathcal T_{\mathrm{out}}$, where the time
$\mathcal T_{\mathrm{out}}$ of the outer passage is bounded together with its derivatives in
$\epsilon$ and $r\partial_r$.
\item Let $\eta>0$ be fixed and $\epsilon=d\eta/r^2$, where $\epsilon\le\epsilon_1$ and
$r\le r_1$. Then the level $\mathcal E_P(r)=\frac{r^2}dg_{\mathrm{cyc}}(1)$ and the period of
$P_r$ satisfy
\[
 r\,\frac{d\mathcal E_P}{dr}=\frac{2r^2}d\bigl(g_0+O(\epsilon)+O(r)\bigr),\qquad
 r\,\frac{d\mathcal T_P}{dr}=-\frac1r+O(1).
\]
After decreasing $\epsilon_1$ \textup{(}absolutely\textup{)} and $r_1$, the derivative
$d\mathcal T_P/d\mathcal E_P$ has the sign $-s_1$; thus the cycles $P_r$ form an analytic
family which is parametrized by the level and has a twist.
\end{enumerate}
\end{proposition}

\begin{proof}
(a) For $\epsilon=0$ the slow equations are $b+LGp_0=0$ and $L\nabla W(y_0-b)=0$, by
Lemma~\ref{lem:wl-closing}(b) and the remark preceding the proposition. Their solution in the
indicated set is $p_0=p^\circ/L$, $y_0=y^\circ+b$, by Lemma~\ref{lem:wl-W}(a). The matrix of
the derivatives of $(\mathsf F^\flat_1,\mathsf F^\flat_2)$ with respect to $(y_0,p_0)$ at this
point has the blocks $0$, $LG$ in the first row and $-L\nabla^2W(y^\circ)$, $\ast$ in the
second one; its determinant is, up to the sign,
$L^{2l}\det G\cdot\det\nabla^2W(y^\circ)$, and $|\det G|\ge\frac12$,
$|\det\nabla^2W(y^\circ)|\ge(4\pi^2\cdot0.97)^l\kappa^2$. All these quantities depend
continuously on $(G,b)\in\mathfrak K$ and $L$, so the implicit function theorem gives
$\epsilon_1$, $\rho_c$ and the slow solution, with absolute bounds; decreasing $\epsilon_1$, we
may assume $\epsilon_1\le\frac14b_-\rho_c$ (this is used in Lemma~\ref{lem:wl-slow-C}). By
Lemma~\ref{lem:wl-closing}(a) the functions $(\mathsf F_1,\mathsf F_2)$ differ from the slow
ones by $O(r)$ in $C^1$ on the compact set under consideration; a map which is close in $C^1$
to a map with a nondegenerate zero and a uniformly invertible derivative has exactly one zero
nearby, which gives the solution for $r\le r_1$ and its properties. At the solution
$g=\mathsf K_\epsilon(y_0,p_0)+O(r)=\mathsf K_G(p^\circ)/L^2+O(\epsilon)+O(r)$, with the
derivatives in $L$.

(b) The orbit is closed and crosses $\Sigma_-$ exactly once in a period; hence this period is
its minimal period, and the cycle is simple. In one period the lift of $X$ increases by one and $y$, before the change of the lift, decreases
by $b$; hence $z=y+bX$ returns to its value and the winding is $(1,0)$
\textup{(}Figure~\ref{fig:long-rotation}(b)\textup{)}. The period is the sum
of the times $1/r$ and $\mathcal T_{\mathrm{out}}$, and the latter is a smooth function of the
point, $g$, $\epsilon$ and $r$ up to $r=0$.

(c) For a fixed $\eta$ the derivative along the family is the operator
$r\partial_r-2\epsilon\partial_\epsilon$. Applied to
$\mathcal E_P=\frac{r^2}dg_{\mathrm{cyc}}(1)$ it gives
$\frac{r^2}d(2g_{\mathrm{cyc}}+r\partial_rg_{\mathrm{cyc}}-2\epsilon\partial_\epsilon
g_{\mathrm{cyc}})$, and $g_{\mathrm{cyc}}(1)=g_0+O(\epsilon)+O(r)$, $\epsilon\partial_\epsilon
g_{\mathrm{cyc}}=O(\epsilon)+O(r)$, $r\partial_rg_{\mathrm{cyc}}=O(r)$. Applied to
$\mathcal T_P$ it gives $-1/r+O(1)$ by (b). Since $|g_0|\ge\frac14b_-^2$, the first
derivative has the sign $s_1$ if the absolute term $O(\epsilon)$ is less than
$\frac1{16}b_-^2$ and $r$ is small; then $d\mathcal T_P/d\mathcal E_P<0$ for $s_1=1$ and
$>0$ for $s_1=-1$.
\end{proof}

The family $P_r$ continues the regular rotations of Proposition~\ref{prop:wall-regular}. For
$\eta=0$ the first two equations of \eqref{eq:wl-system} are those of the pendulum; let
$e_{\mathrm{in}}(r)$ be its energy for which the time of the passage from $-\mathsf a$ to
$\mathsf a$ is $1/r$. It is an increasing function of $r$ which tends to zero with $r$. In
the case when all the signs are $-1$ we decrease $r_1$ so that
$e_{\mathrm{in}}(r_1)<\frac12e_*$,
where $e_*$ is the turning point of Lemma~\ref{lem:wall-branch}(c); in the case $s_1=1$ no
condition is needed. Then $\hat s_1=s_1\sign\mathcal E_0'(e)=1$ and $\hat s_i=s_i$ for
$i\ge2$ in \eqref{eq:wall-selected} for $0<e\le e_{\mathrm{in}}(r_1)$, because
$\sign\mathcal E_0'=s_1$ there.

\begin{lemma}[junction]\label{lem:wl-junction}
Let $r_0\in(0,r_1]$ be a node constant. After decreasing $r_0$ \textup{(}by a condition
which depends only on the data\textup{)} there is $\eta_3>0$ such that for $0<\eta\le\eta_3$
and $\frac12r_0\le r\le r_0$ the cycle $P_r$ is the regular rotation $\gamma^1(e)$ of
Proposition~\textup{\ref{prop:wall-regular}} with $\mathcal E_0(e)=\mathcal E_P(r)$, and
$e=e_{\mathrm{in}}(r)+o(1)$ as $\eta\to0$.
\end{lemma}

\begin{proof}
For $r$ in the compact interval $[\frac12r_0,r_0]$ the inner time $1/r$ is bounded, and the
closing equations of Proposition~\ref{prop:wl-cycles}(a) with $L=1$ depend analytically on
$\epsilon$ up to $\epsilon=0$. For $\epsilon=0$ the momentum $p=p_0$ is constant, the pendulum
has the energy $e=e_{\mathrm{in}}(r)$, its full turn takes the time $T(e)$, and
$\mathsf F_1=b+rT(e)Gp_0$. In the original variables $DJ=rGp_0$, so $\mathsf F_1=0$ means
$\varpi(\mathcal E,J)=0$, that is, $J=J_0(e)$ in \eqref{eq:wall-branch}. Further
$\mathsf F_2=-r\int_0^{T(e)}\nabla Z\bigl(y_0+b\,(X(t)-t/T(e))\bigr)\,dt$, where $X$ is the
turn of the pendulum which starts at $-\mathsf a$. Let $t_{\mathsf a}$ be the time in which
it reaches $x=0$; the integrand is periodic in $t$ with the period $T(e)$, so
\[
 \int_0^{T(e)}Z\bigl(y_0+b\,(X(t)-t/T(e))\bigr)\,dt=T(e)\,\bar Z_e\bigl(y_0-b\,t_{\mathsf
 a}/T(e)\bigr)
\]
with the function $\bar Z_e$ of \eqref{eq:wall-Z-int}, and $y_0-bt_{\mathsf a}/T(e)$ is the
value of $z$ at the moment when $x=0$. Thus for $\epsilon=0$ the solutions of the divided
equations are the points of the section $\{x=0\}$ of the unperturbed cycle of the branch
with the angles at the critical points of\/ $\bar Z_e$. By Lemma~\ref{lem:wall-return}(c) the
function $\bar Z_e$ is a sum of harmonics with positive amplitudes, one for each $z_i$, and
the same holds for $r\to0$ for the limit function $W(\cdot-b)$ of
Lemma~\ref{lem:wl-closing}(b), with the convergence of the divided equations stated there.
Each critical point is labelled by the vector of the types (maximum or minimum) of the
harmonics, and for $r_0$ small the solution of Proposition~\ref{prop:wl-cycles}(a), which is
the critical point of the type of $y^\circ$, is the critical point of\/ $\bar Z_e$ with the
same labels. By Lemma~\ref{lem:wl-W}(a) and the choice of $r_1$ these labels are those of
\eqref{eq:wall-selected}: the maximum of the first harmonic, and for $i\ge2$ the maximum if
$s_i=\hat s_i=1$ and the minimum otherwise. Hence for small $\eta$ the point of $P_r$ on the
section $\{x=0\}$ is a fixed point of the return map $\mathcal P^1_{\mathcal E}$ with
$\mathcal E=\mathcal E_P(r)$, close to $(z_0(e),J_0(e))$, where $\mathcal E_0(e)=\mathcal E$
and $e=e_{\mathrm{in}}(r)+o(1)$; here we use that $\mathcal E_0'\ne0$ on the compact set
$\mathsf K_e=[\frac12e_{\mathrm{in}}(\frac12r_0),2e_{\mathrm{in}}(r_0)]$, which does not
contain the turning point. By the uniqueness in Proposition~\ref{prop:wall-regular}(a),
applied with this $\mathsf K_e$, it is the fixed point of the cycle $\gamma^1(e)$.
\end{proof}

The number
\begin{equation}\label{eq:wl-mark}
 e_\flat=e_{\mathrm{in}}\bigl(\tfrac34r_0\bigr)
\end{equation}
is the \emph{mark} of the model. It does not depend on the direction $\sigma$ if the same
numbers $\mathsf a$ and $r_0$ are used for the two directions, as we shall do: the time of
the passage of the pendulum from $-\mathsf a$ to $\mathsf a$ is the same for the profile
$V(x)$ and for the reflected one. By the lemma, for small $\eta$ the cycle $P_r$ with
$r=\frac34r_0$ is the regular rotation with a label $e_\flat+o(1)$; so the family $P_r$,
$r\le r_0$, and the family of the regular rotations $\gamma^1(e)$, $e\ge e_\flat$, have a
common part and together form one analytic family. If all the signs are $-1$, then
$e_\flat<e_*$.

\subsection{Links in mixed variables}\label{ss:wl-links}
A \emph{link} is a piece of an orbit between two consecutive crossings of\/ $\Sigma_+$: an
outer passage, the change of the lift, and an inner passage as in Lemma~\ref{lem:wl-bvp}. It
is determined by the data $(y_0,p_0,L)$ of its inner passage: its beginning is the point
$\mathcal O_g^{-1}(y_0-b,p_0)$ of\/ $\Sigma_+$, where $g$ is the level of the inner passage,
and its end is the end of the inner passage. On $\Sigma_+$ we use the \emph{mixed
coordinates}
\[
 q=y_1,\qquad\theta=y_\perp-\omega\,y_1\in\T^{l-1},\qquad u=p_1+\omega\cdot p_\perp,\qquad
 j=p_\perp ,
\]
where $q$ is taken in a lift near $y^\circ_1$; then $p\cdot dy=u\,dq+j\cdot d\theta$ and
$\mathsf K_G(p)=\widetilde{\mathsf K}(u,j):=\mathsf K_G(u-\omega\cdot j,j)$. The quadratic
form $\widetilde{\mathsf K}$ has constant second derivatives; we denote the block of the
second derivatives in $j$ by\/ $\mathsf M_\perp$. Since $|\omega|\le\tau_{\mathrm a}/b_-$, we have
$\|\mathsf M_\perp-\diag(s_2,\dots,s_l)\|\le3\tau_{\mathrm a}/b_-^2$. Let $(u^\circ,j^\circ)$ be the
mixed coordinates of $p^\circ$. Then
\[
 \widetilde{\mathsf K}_u(u^\circ,j^\circ)=(Gp^\circ)_1=-b_1,\qquad
 \widetilde{\mathsf K}_j(u^\circ,j^\circ)=(Gp^\circ)_\perp-\omega\,(Gp^\circ)_1=0,\qquad
 \widetilde{\mathsf K}(u^\circ,j^\circ)=g_0 .
\]
We denote the coordinates of the beginning of a link by $(q,\theta,u,j)$ and those of its
end by $(q^+,\theta^+,u^+,j^+)$. The lift of $q^+$ is chosen so that $\varphi:=q^+-q$ is
small, and the increment $\theta^+-\theta$ is taken in a small lift. We put
\[
 \mathfrak e=\epsilon+|g-g_0|+|j^+-j^\circ| .
\]

\begin{lemma}[links]\label{lem:wl-link}
After decreasing $\epsilon_1$ \textup{(}absolutely\textup{)}, there are absolute numbers
$\varphi_0\in(0,\frac1{20}b_-]$ and $\rho_m\in(0,\rho_c]$ and a node constant
$r_2\in(0,r_1]$ such that the following holds for $0<r\le r_2$,
$0\le\epsilon\le\epsilon_1$ and\/ $|g-g_0|\le\rho_m$. For every $(q,\theta,q^+,j^+)$ with
$|\varphi|\le\varphi_0$ and\/ $|j^+-j^\circ|\le\rho_m$ there is exactly one link of the level
$g$ which begins at a point with the angles $(q,\theta)$, ends at a point with the first
angle $q^+$ and the transverse momentum $j^+$, and whose inner passage has
$|p_0-p^\circ|\le\rho_c$ and\/ $|L-1|\le\frac14$. Its data are analytic in
$(q,\theta,q^+,j^+,g,\epsilon)$ and $r$, and
$|(u,j)-(u^\circ,j^\circ)|\le C_{\rm abs}(\rho_m+\epsilon)$.
Let $\mathcal S$ be the integral of the form $\frac d{rA}\,v\,dX+p\cdot dy$ along the link
minus $j^+\cdot(\theta^+-\theta)$. Then:
\begin{enumerate}[label=\textup{(\alph*)},leftmargin=*]
\item $u=-\partial_q\mathcal S$, $u^+=\partial_{q^+}\mathcal S$,
$j=j^+-\partial_\theta\mathcal S$, $\theta^+=\theta-\partial_{j^+}\mathcal S$.
\item For $r>0$ the map from $(q,\theta,q^+,j^+)$ to the beginning $(q,\theta,u,j)$ of the
link is a local diffeomorphism; its inverse is the map
$\mathfrak p\mapsto(q,\theta,q^+,j^+)(\mathfrak p,\mathcal R_+\mathfrak p)$, where $\mathcal R_+$ is the
return map of\/ $\Sigma_+$ along the level $g$.
\item For $\epsilon=0$ the function $\mathcal S$ depends only on $(\varphi,j^+)$; we denote it
by\/ $\mathsf f(\varphi,j^+)$, the \emph{free action}. The function
$\mathsf R=(\mathcal S-\mathsf f)/\epsilon$ is analytic, its derivatives of positive orders
are bounded, and
\[
 u=\mathsf f_\varphi(\varphi,j^+)+\epsilon F_-,\quad u^+=\mathsf f_\varphi(\varphi,j^+)+\epsilon
 F_+,\quad j=j^+-\epsilon\,\partial_\theta\mathsf R,\quad
 \theta^+=\theta-\mathsf f_j(\varphi,j^+)-\epsilon\,\partial_{j^+}\mathsf R,
\]
where $F_-=-\partial_q\mathsf R$, $F_+=\partial_{q^+}\mathsf R$ and\/ $\mathsf f_j$ is the
derivative in the second argument.
\item With the derivatives of orders at most $K_0-2$ in $(q,\theta,q^+,j^+)$,
\begin{equation}\label{eq:wl-link-limits}
\begin{aligned}
 F_-&=\frac1{b_1}\,Z(q+b_1,\theta+\omega q+b_\perp)+O(\mathfrak e)+O(r),\\
 F_+&=\frac1{b_1}\,Z(q^+,\theta+\omega q^+)+O(\mathfrak e)+O(r),\\
 \partial_\theta\mathsf R&=-\partial_\theta\mathcal W(q,\theta)+O(\mathfrak e+|\varphi|)+O(r),\\
 \partial_{j^+}\mathsf R&=\mathsf R^\flat_j+O(r).
\end{aligned}
\end{equation}
Here the terms $O(r)$ have node constants, while the terms $O(\mathfrak e)$ and
$O(\mathfrak e+|\varphi|)$ are analytic functions which do not depend on $r$ and vanish for
$\epsilon=0$, $g=g_0$, $j^+=j^\circ$ \textup{(}and $\varphi=0$\textup{)}; they and their
derivatives in $(q,\theta,q^+)$ are bounded by absolute constants times $\mathfrak e$
\textup{(}respectively $\mathfrak e+|\varphi|$\textup{)}, and their derivatives which involve
$j^+$ are bounded by absolute constants. The function $\mathsf R^\flat_j$ is an analytic function of
$(q,\theta,q^+,j^+)$, $g$, $\epsilon$ and the normalized data, which does not depend on $r$ and
is bounded together with its derivatives by absolute constants. In particular $\partial_{q^+}F_-$ and $\partial_qF_+$ are $O(\mathfrak e)+O(r)$, and on the
diagonal $q^+=q$
\[
 F_+-F_-=-\partial_q\mathcal W(q,\theta)+O(\mathfrak e)+O(r).
\]
\end{enumerate}
\end{lemma}

\begin{proof}
\emph{Existence.} By Lemma~\ref{lem:wl-bvp}(d) and the properties of the outer map, the
beginning of the link with the inner data $(y_0,p_0,L)$ has $y=y_0-b+O(r)$,
$p=p_0+O(\epsilon r)$, its end has $(y,p)=\varphi^L_\epsilon(y_0,p_0)+O(r)$, and the level is
$\mathsf K_\epsilon(y_0,p_0)+O(r)$. Hence the map
$(y_0,p_0,L)\mapsto(q,\theta,q^+,j^+,g)$ differs by $O(r)$ in $C^1$ from its slow analogue,
and for $\epsilon=0$ the latter is given by
\[
 (q,\theta)=\bigl(y_{0,1}-b_1,\ y_{0,\perp}-b_\perp-\omega(y_{0,1}-b_1)\bigr),\quad
 \varphi=b_1+L\,\widetilde{\mathsf K}_u(u,j),\quad j^+=j,\quad g=\widetilde{\mathsf K}(u,j),
\]
where $(u,j)$ are the mixed coordinates of $p_0$; indeed, during the slow time $L$ the angle
$y$ increases by $LGp_0$, and $(Gp)_1=\widetilde{\mathsf K}_u$,
$(Gp)_\perp-\omega(Gp)_1=\widetilde{\mathsf K}_j$. The last three relations, as equations
for $(u,j,L)$, have at the point $(u^\circ,j^\circ,1)$ the Jacobian matrix with the rows
$(L\widetilde{\mathsf K}_{uu},L\widetilde{\mathsf K}_{uj},\widetilde{\mathsf K}_u)$,
$(0,1,0)$, $(\widetilde{\mathsf K}_u,\widetilde{\mathsf K}_j,0)$, whose determinant is
$\pm\widetilde{\mathsf K}_u^2=\pm b_1^2$; their solution for $\varphi=0$, $j^+=j^\circ$,
$g=g_0$ is $(u^\circ,j^\circ,1)$, and $L=1-\varphi/b_1+O(\rho_m)$. Thus for $\epsilon=0$ the
slow map is a diffeomorphism of a fixed neighbourhood, equivariant under the shifts of the
angles. For $\epsilon>0$ it is periodic in the angles and differs from the map with
$\epsilon=0$ by $O(\epsilon)$ in $C^1$, with an absolute constant; we decrease $\epsilon_1$ so
that it is still a diffeomorphism with an absolutely bounded inverse, and so that
$C_{\rm abs}(\rho_m+\epsilon_1)\le\rho_c$ for the constant in the bound for $(u,j)$. A map
which is close to the slow map in $C^1$, modulo the common shift of the angles, is a
diffeomorphism onto an image which contains a slightly smaller set. This gives the existence and the uniqueness, with absolute $\varphi_0$, $\rho_m$
and a node constant $r_2$.

(a) For orbit segments of one level the differential of the integral of the canonical form
is the difference of its values at the ends, and $dX=0$ on $\Sigma_+$; thus the differential
of the integral is $u^+dq^++j^+\cdot d\theta^+-u\,dq-j\cdot d\theta$, and we subtract
$d\bigl(j^+\cdot(\theta^+-\theta)\bigr)$.

(b) The link is determined by its beginning, since the return map is a local
diffeomorphism for $r>0$; hence the composition of the two maps in (b), in the indicated
order, is the identity of the space of the mixed data. Thus the differential of the first map
has a left inverse; since the dimensions are equal, it is invertible, and the second map is
its inverse.

(c) For $\epsilon=0$ the system \eqref{eq:wl-system} is invariant under the translations of
$y$, which act on the mixed data by translations of $(q,\theta)$ and $q^+$. Since $\mathcal S$
is analytic in $\epsilon$, the quotient $\mathsf R$ is analytic. The formulas follow from (a),
and they show that the derivatives of $\mathsf R$ are bounded: for instance
$F_-=(u-u|_{\epsilon=0})/\epsilon$ at fixed mixed data, which is bounded with the derivatives
because $u$ is analytic in $\epsilon$.

(d) Consider first the slow link, $r=0$, of the strength $\epsilon$: the beginning $(y,p)$
is shifted to $(y+b,p)$, this point lies on $\{\mathsf K_\epsilon=g\}$, and the end is its
image under $\varphi^L_\epsilon$. The level condition at the shifted point reads
\[
 \widetilde{\mathsf K}(u,j)+\epsilon\,Z(q+b_1,\theta+\omega q+b_\perp)=g .
\]
We differentiate it with respect to $\epsilon$ at fixed mixed data. For $\epsilon=0$ we have
$j=j^+$, and $u$ is the solution of $\widetilde{\mathsf K}(u,j^+)=g$ near $u^\circ$, so that
$\widetilde{\mathsf K}_u=-b_1+O(\mathfrak e)$ and $\widetilde{\mathsf K}_j=O(\mathfrak e)$ there.
Hence $\partial_\epsilon u=Z(q+b_1,\theta+\omega q+b_\perp)/b_1+O(\mathfrak e)$, the derivative
$\partial_\epsilon j$ being bounded; integrating over the strength gives the formula for the
slow $F_-$. At the end of the slow link $\mathsf K_\epsilon=g$ as well, since the slow flow
preserves $\mathsf K_\epsilon$; the end point has the coordinates
$(q^+,\theta^++\omega q^+)$ and $(u^+,j^+)$, and $\theta^+-\theta=O(\mathfrak e)$, because for
$\epsilon=0$ it is equal to $L\widetilde{\mathsf K}_j$. Differentiating at fixed
$(q^+,j^+)$ we get the formula for $F_+$. Further, $j^+-j$ is the increment of $p_\perp$, that
is, $-\epsilon\int_0^L\partial_{y_\perp}Z\,dt'$ along the slow path. For $\epsilon\to0$ the path
is $y+b+t'Gp$ with $Gp=-b+O(\mathfrak e)$ and $L=1-\varphi/b_1+O(\mathfrak e)$, so
\[
 \frac{j^+-j}\epsilon=-\int_0^1\partial_{y_\perp}Z(y+b-t'b)\,dt'+O(\mathfrak e+|\varphi|)
 =-\partial_{y_\perp}W(y)+O(\mathfrak e+|\varphi|),
\]
and $\partial_{y_\perp}W(q,\theta+\omega q)=\partial_\theta\mathcal W(q,\theta)$. The slow
remainders are analytic functions which vanish for $\epsilon=0$, $g=g_0$, $j^+=j^\circ$
(and, in the formula for $\partial_\theta\mathsf R$, $\varphi=0$), so their derivatives in
$(q,\theta,q^+)$ have the same
bounds. Finally, by Lemma~\ref{lem:wl-bvp}(d) the mixed data of the long link differ from
those of the slow link by $O(r)$, with the derivatives in $\epsilon$; dividing by $\epsilon$ as
in (c) we obtain the terms $O(r)$. The last formula of (d) is obtained in the same way. Let
$\Theta^\flat$ be the increment $\theta^+-\theta$ of the slow link with the given mixed data
$(q,\theta,q^+,j^+)$, as a function of these data, of $g$ and of $\epsilon$, and let
$\mathsf R^\flat_j=-(\Theta^\flat-\Theta^\flat|_{\epsilon=0})/\epsilon$. By the existence part
of the proof the slow links are analytic up to $\epsilon=0$, with absolute bounds, so
$\mathsf R^\flat_j$ is an analytic function with absolute bounds which does not depend on $r$.
By (c), $\partial_{j^+}\mathsf R=-(\Theta-\Theta|_{\epsilon=0})/\epsilon$, where $\Theta$ is the
increment $\theta^+-\theta$ of the long link with the same data, and $\Theta-\Theta^\flat=O(r)$
with the derivatives in $\epsilon$; dividing by $\epsilon$ we get
$\partial_{j^+}\mathsf R-\mathsf R^\flat_j=O(r)$. On the diagonal
\[
 \frac{Z(q,\theta+\omega q)-Z(q+b_1,\theta+\omega q+b_\perp)}{b_1}
 =-\frac1{b_1}\int_0^1\frac d{dt}Z\bigl(q+tb_1,\theta+\omega q+tb_\perp\bigr)\,dt
 =-\partial_q\mathcal W(q,\theta),
\]
because $\frac d{dt}=b_1(\partial_1+\omega\cdot\partial_\perp)$ along the segment.
\end{proof}

\subsection{The free action and its exponential curvature}\label{ss:wl-curvature}
Let $T(e)=\int_0^1(2A(e-V(x)))^{-1/2}dx$ be the period of the turn of the pendulum with the
energy $e>0$, as in Section~\ref{ss:active-branches}.

\begin{lemma}[the period near the separatrix]\label{lem:wl-period}
For $0<e\le1$,
\[
 T(e)=\frac1{\lambda_s}\log\frac1e+O(1),\qquad e\,T'(e)\to-\frac1{\lambda_s}\ \ (e\to0),
 \qquad|e^kT^{(k)}(e)|\le C_k\quad(k\ge1).
\]
\end{lemma}

\begin{proof}
Near the maximum of $V$ we use the analytic coordinate $\xi$ with $-2AV(X)=\lambda_s^2\xi^2$,
$\xi=X+O(X^2)$, on an interval $|\xi|\le\xi_0$; outside it the integrand is analytic in $e$
up to $e=0$. On the interval
\[
 \int\frac{dX}{\sqrt{2A(e-V)}}=\int_{-\xi_0}^{\xi_0}\frac{X'(\xi)\,d\xi}{\sqrt{2Ae+\lambda_s^2
 \xi^2}},\qquad X'(\xi)=1+O(|\xi|).
\]
The part with the numerator $1$ is $\frac2{\lambda_s}\operatorname{arcsinh}
(\lambda_s\xi_0/\sqrt{2Ae})$, which is $\frac1{\lambda_s}\log\frac1e+O(1)$, and $e^k$ times its
$k$-th derivative is bounded and tends to $-1/\lambda_s$ for $k=1$. In the remaining part the
numerator is $O(|\xi|)$; this part is bounded, and the substitution $\xi=\sqrt e\,t$ shows that
its $k$-th derivative in $e$ is $O(e^{1/2-k})$.
\end{proof}

\begin{lemma}[free links]\label{lem:wl-free}
Let $\epsilon=0$. After decreasing $\rho_m$ \textup{(}absolutely\textup{)}, there is a node
constant $r_3\in(0,r_2]$ such that the following holds for
$0<r\le r_3$, $|g-g_0|\le\rho_m$, $|\varphi|\le\varphi_0$, $|j-j^\circ|\le\rho_m$; derivatives
$\partial$ are taken with respect to $(\varphi,j)$, and $j=j^+$.
\begin{enumerate}[label=\textup{(\alph*)},leftmargin=*]
\item Let $e>0$ be the energy of the pendulum on the free link with the data $(\varphi,j)$.
Then exactly
\[
 g=\widetilde{\mathsf K}(u,j)+\frac{d\,e}{r^2},\qquad\varphi=b_1+rT(e)\,\widetilde{\mathsf
 K}_u(u,j),\qquad\mathsf f_\varphi=u,\qquad-\mathsf f_j=rT(e)\,\widetilde{\mathsf K}_j(u,j).
\]
\item Let $u^0=u^0(j)$ be the solution of $\widetilde{\mathsf K}(u^0,j)=g$ near $u^\circ$,
$k^0=\widetilde{\mathsf K}_u(u^0,j)$ and $L^0=(\varphi-b_1)/k^0$. Then $0.85\le L^0\le1.15$,
and $0.95\le L^0\le1.05$ for $\varphi=0$;
$C^{-1}\exp(-L^0/\varrho_r)\le e\le C\exp(-L^0/\varrho_r)$,
\[
 \mathsf f_{\varphi\varphi}=\frac{\partial_eu}{\partial_e\varphi}>0,\qquad
 C^{-1}\frac e{r^3}\le\mathsf f_{\varphi\varphi}\le C\frac e{r^3},
\]
and for $k\ge1$
\[
 |\partial^k\log e|\le C_kr^{-k},\qquad|\partial^k(\mathsf f_\varphi-u^0)|\le C_k\,e\,
 r^{-2-k},\qquad|\partial^k\mathsf f_{\varphi\varphi}|\le C_kr^{-k}\,\mathsf f_{\varphi\varphi}.
\]
\item $-\mathsf f_j=(\varphi-b_1)\,\widetilde{\mathsf K}_j(u,j)/\widetilde{\mathsf K}_u(u,j)$
with $u=\mathsf f_\varphi$; the derivatives of\/ $\mathsf f_j$ are bounded by absolute
constants.
\item Let\/ $|g-g_0|\le\frac12\rho_m$. After decreasing $\tau_{\mathrm a}$
\textup{(}absolutely\textup{)}, there is exactly one $j_0$ with $|j_0-j^\circ|\le\frac12\rho_m$ and\/
$\mathsf f_j(0,j_0)=0$, and $|j_0-j^\circ|\le C_{\rm abs}|g-g_0|+Ce/r^2$. Let
\[
 \alpha_r=\mathsf f_{\varphi\varphi}(0,j_0),\qquad u_0(j)=\mathsf f_\varphi(0,j).
\]
Then $\widetilde{\mathsf K}_j(u_0(j_0),j_0)=0$ and
\[
 \partial_ju_0(j_0)=-\alpha_r\,rT(e_0)\,\widetilde{\mathsf K}_{uj},\qquad
 rT(e_0)=-\frac{b_1}{\widetilde{\mathsf K}_u(u_0(j_0),j_0)}\in[0.9,1.1],
\]
where $e_0$ is the energy of the free link with the data $(0,j_0)$ and\/
$\widetilde{\mathsf K}_{uj}$ is the mixed block of the second derivatives.
\end{enumerate}
\end{lemma}

\begin{proof}
(a) For $\epsilon=0$ the momentum $p$ is constant along the link, and the angle $y$
increases by $rT(e)Gp$ during the full turn of the pendulum, in which the inner and the outer
passage take together the time $T(e)$; the change of the lift adds $b$. In the mixed
variables this gives the increments $b_1+rT\widetilde{\mathsf K}_u$ of $q$ and
$rT\widetilde{\mathsf K}_j$ of $\theta$. The level is $\frac d{r^2}e+\widetilde{\mathsf K}$.
The last two relations follow from Lemma~\ref{lem:wl-link}(a),(c).

(b) By the first relation $u-u^0=O(e/r^2)$, with $\partial_eu=-d/(r^2\widetilde{\mathsf
K}_u)>0$, since $\widetilde{\mathsf K}_u<0$ near $u^\circ$. The bounds for $L^0$ follow from
$|\varphi|\le\frac1{20}b_-$ and $|k^0+b_1|\le C_{\rm abs}\rho_m$, after the decrease of $\rho_m$
in the statement, which makes $C_{\rm abs}\rho_m/b_-$ small; we also take
$\rho_m\le\frac14b_-^2$. Put
$e=c\exp(-L^0/\varrho_r)$ with a constant $c>0$. By Lemma~\ref{lem:wl-period},
$rT(e)=L^0-\varrho_r\log c+O(r)$, where the constant in $O(r)$ does not depend on $c$ for
$c$ in a compact subset of $(0,\infty)$, and so the residual of the second relation is
\[
 b_1+rT(e)\widetilde{\mathsf K}_u(u,j)-\varphi=-\varrho_rk^0\log c+O(r)+O(e/r^2).
\]
Since $k^0<0$, it has the sign of $\log c$ for $c=c_1$ large and $c=c_1^{-1}$, if $r$ is
small. Between these two values
\[
 \partial_e\varphi=rT'(e)\widetilde{\mathsf K}_u+rT(e)\widetilde{\mathsf K}_{uu}\partial_eu,
\]
where the first term is $\frac r{\lambda_se}|k^0|(1+o(1))$ by Lemma~\ref{lem:wl-period} and the
second one is $O(r^{-2})$, which is much smaller, since $e$ is exponentially small. Hence there
is exactly one root, and $\partial_e\varphi$ is comparable with $r/e$. The root corresponds to
the free link with the given data: by Lemma~\ref{lem:wl-link} its inner time is near $1/r$,
and the outer time is bounded, so $rT(e)$ is near $L^0$. Thus
$\mathsf f_{\varphi\varphi}=\partial_\varphi u=\partial_eu/\partial_e\varphi$ is positive and
comparable with $e/r^3$. For the derivatives we solve the second relation for $\log e$. The
derivative of the residual with respect to $\log e$ is $e\,\partial_e\varphi$, which is
comparable with $r$; every derivative of the residual which contains at least one
differentiation in $\log e$ is $O(r)$, by Lemma~\ref{lem:wl-period} and because
$e\partial_eu=O(e/r^2)$; the derivatives in $(\varphi,j)$ alone are bounded. By induction on
the order, implicit differentiation gives $|\partial^k\log e|\le C_kr^{-k}$: in the formula
for the $k$-th derivative every product of lower derivatives has the total order $k$, and
the division by the coefficient comparable with $r$ is compensated by the factor $r$ of the
coefficients which contain a differentiation in $\log e$. Then
$\mathsf f_\varphi-u^0=u-u^0=O(e/r^2)$ gives the second bound, and
$\mathsf f_{\varphi\varphi}=-\frac d{r^3}\,e\,\bigl(\widetilde{\mathsf K}_u\cdot
e\partial_e\varphi/r\bigr)^{-1}$, where the last factor is bounded away from zero with the
derivatives $O(r^{-k})$, gives the third one.

(c) Eliminate $rT(e)$ between the second and the fourth relation of (a). The derivatives of
$u=u^0+O(e/r^2)$ are bounded, and $u^0$, $\widetilde{\mathsf K}$ are absolute.

(d) For $\varphi=0$ we have $\mathsf f_j=b_1\widetilde{\mathsf K}_j/\widetilde{\mathsf K}_u$,
which vanishes exactly when $\widetilde{\mathsf K}_j(u_0(j),j)=0$. For $g=g_0$ the function
$j\mapsto\widetilde{\mathsf K}_j(u^0(j),j)$ vanishes at $j^\circ$, and its derivative there is
$\mathsf M_\perp+\widetilde{\mathsf K}_{ju}\partial_ju^0=\mathsf M_\perp$, because
$\partial_ju^0=-\widetilde{\mathsf K}_j/\widetilde{\mathsf K}_u=0$ at $j^\circ$; and\/
$\mathsf M_\perp$ is invertible. The dependence of this zero on the level is weak:
its derivative in $g$ is $-\mathsf M_\perp^{-1}\widetilde{\mathsf K}_{ju}/\widetilde{\mathsf
K}_u$, and $\widetilde{\mathsf K}_{ju}=O(\tau_{\mathrm a}/b_-)$; so for small
$\tau_{\mathrm a}$ the zero stays within $\frac14\rho_m$ of $j^\circ$ for
$|g-g_0|\le\frac12\rho_m$. Since $u_0-u^0=O(e/r^2)$ with the derivatives, the implicit
function theorem gives $j_0$. At the point $(0,j_0)$ consider the relations (a) with $u$ as an
independent variable: at a fixed $u$ the first one gives
$\partial_je=-\frac{r^2}d\widetilde{\mathsf K}_j=0$, hence the derivative of $\varphi$ in $j$ at
fixed $u$ is $rT(e_0)\widetilde{\mathsf K}_{uj}$. Therefore
\[
 \partial_ju_0=\partial_j\mathsf f_\varphi\big|_\varphi=-\partial_j\varphi\big|_u\cdot
 \partial_\varphi u\big|_j=-rT(e_0)\,\widetilde{\mathsf K}_{uj}\,\alpha_r .
\]
Finally $rT(e_0)=-b_1/\widetilde{\mathsf K}_u$ by the second relation with $\varphi=0$.
\end{proof}

The curvature $\alpha_r$ is exponentially small in $1/\varrho_r$, while the mixed derivative
$\partial_ju_0(j_0)$ is proportional to it with a bounded factor; no power of $1/r$ is lost.
The constants of Lemma~\ref{lem:wl-free} depend on the profile $V$; the next lemma
replaces them by bounds which allow sequences of different data.

\begin{lemma}[node thresholds]\label{lem:wl-thresholds}
After decreasing $\epsilon_1$ \textup{(}absolutely\textup{)}, for every data $A,d,G,b,V$
satisfying \ref{B1} with $\tau_w\le\tau_{\mathrm a}$ and \ref{B2} there is $r_0^\sharp\in(0,r_3]$ such
that for $0<r\le r_0^\sharp$ and $0<\epsilon\le\epsilon_1$ the following holds.
\begin{enumerate}[label=\textup{(T\arabic*)},leftmargin=*]
\item The terms $O(r)$ of Lemmas~\ref{lem:wl-closing} and~\ref{lem:wl-link}, including that
of $\partial_{j^+}\mathsf R$ in Lemma~\ref{lem:wl-link}(d), and of
Proposition~\ref{prop:wl-cycles}(a), with their derivatives of orders at most $K_0-2$, are
bounded by $\varrho_r^{1/2}$, and the level $g=g_{\mathrm{cyc}}(1)$ of $P_r$ satisfies
$|g-g_0|\le\frac12\rho_m$; since $\rho_m\le\frac14b_-^2\le|g_0|$, it has the sign $s_1$.
\item For every $g$ with $|g-g_0|\le\rho_m$,
\[
 |\partial^k\mathsf f_{\varphi\varphi}|\le\varrho_r^{-2k}\,\mathsf f_{\varphi\varphi}\ \ (1\le
 k\le K_0),\qquad\|\mathsf f_{\varphi\varphi}\|_{C^{K_0}}\le e^{-0.75/\varrho_r}
\]
on the set $\{|\varphi|\le\varphi_0,\ |j-j^\circ|\le\rho_m\}$; and for every $g$ with
$|g-g_0|\le\frac12\rho_m$, for which $\alpha_r$ is defined by Lemma~\ref{lem:wl-free}(d),
$e^{-1.2/\varrho_r}<\alpha_r<e^{-0.8/\varrho_r}$.
\item On the same set
\[
 \|\mathsf f_\varphi-u^0\|_{C^{K_0}}+\|\mathsf f_j-\mathsf f^0_j\|_{C^{K_0}}\le\varrho_r,
 \qquad
 \mathsf f^0_j(\varphi,j)=-(\varphi-b_1)\,\frac{\widetilde{\mathsf K}_j(u^0(j),j)}
 {\widetilde{\mathsf K}_u(u^0(j),j)},
\]
where $\mathsf f^0_j$ is an absolute function.
\end{enumerate}
\end{lemma}

\begin{proof}
(T1) The terms are bounded by $Cr$, and $Cr\le(r/\lambda_s)^{1/2}$ for small $r$; the level
of $P_r$ is $g_0+O(\epsilon)+O(r)$, with an absolute term $O(\epsilon)$, which is less than
$\frac14\rho_m$ after decreasing $\epsilon_1$. (T2) At the point $(0,j_0)$ we have
$L^0=-b_1/k^0\in[0.95,1.05]$ by Lemma~\ref{lem:wl-free}(b), so $\alpha_r$ lies between
$C^{-1}r^{-3}e^{-1.05/\varrho_r}$ and $Cr^{-3}e^{-0.95/\varrho_r}$; on the whole set
$L^0\ge0.85$, hence $\mathsf f_{\varphi\varphi}\le Cr^{-3}e^{-0.85/\varrho_r}$ and its
derivatives of orders at most $K_0$ are at most $Cr^{-3-K_0}e^{-0.85/\varrho_r}$; and
$C_kr^{-k}\le\varrho_r^{-2k}$ for small $r$. (T3) By Lemma~\ref{lem:wl-free}(b),(c) the two
differences are bounded by $Cr^{-2-K_0}e\le Cr^{-2-K_0}e^{-0.85/\varrho_r}$.
\end{proof}

A triple $(\mathfrak d,r,\epsilon)$, where $\mathfrak d=(A,d,G,b,V)$ are data as in
Lemma~\ref{lem:wl-thresholds}, $0<r\le r_0^\sharp(\mathfrak d)$ and $0<\epsilon\le\epsilon_1$,
is called \emph{admissible}. For an admissible triple the objects of
Lemmas~\ref{lem:wl-link} and~\ref{lem:wl-free} are taken at the level $g=g_{\mathrm{cyc}}(1)$
of the cycle $P_r$, and $j_0$, $\alpha_r$, $u_0$ are the corresponding objects of
Lemma~\ref{lem:wl-free}(d).

\subsection{One chart for all ratios of the scales}\label{ss:wl-chart}
For an admissible triple we put
\begin{gather*}
 h=\sqrt\epsilon,\qquad m=\frac h{\sqrt{\alpha_r+h^2}},\qquad\mathsf n=1-m^2,\qquad
 R_0=\varrho_r^4+\sqrt h,\\
 j=j_0+h\,\mathsf p,\qquad\mathsf w=(\theta,\mathsf p),
\end{gather*}
so that $0<m<1$ and $m^2\alpha_r/h^2=\mathsf n$. Let
\[
 F_0(q,\theta)=F_-(q,\theta,q,j_0),\qquad
 \Delta(q,\theta)=F_+(q,\theta,q,j_0)-F_0(q,\theta).
\]
The rescaled coordinates of the beginning of a link are
\[
 \hat q=\frac{q-q_c(\theta)}{R_0},\qquad\hat u=\frac m{h^2R_0}\Bigl(u-u_0(j)-h^2F_0(q,\theta)
 \Bigr),\qquad\mathsf p=\frac{j-j_0}h ,
\]
where $q_c$ is defined in the next lemma, and those of its end are
$\hat q^+$, $\hat u^+$, $\mathsf p^+$, defined by the same formulas with
$(q^+,\theta^+,u^+,j^+)$. We also put $\varphi=mR_0\hat\varphi$. Let $\mathsf p_1\ge1$ be the
absolute number fixed in Lemma~\ref{lem:wl-limit-field} below, and
\[
 \mathfrak B=\{|\hat q|\le2,\ |\hat\varphi|\le2,\ \theta\in\T^{l-1},\ |\mathsf p|\le\mathsf
 p_1+1\}.
\]
A statement about a sequence of objects holds \emph{eventually} if it holds for all large
indices.

\begin{lemma}[the chart]\label{lem:wl-chart}
Let $(\mathfrak d_\nu,r_\nu,\epsilon_\nu)$ be a sequence of admissible triples such that
$\varrho_{r_\nu}\to0$, $\epsilon_\nu\to0$, and the normalized data $(G_\nu,b_\nu)$ converge to
$(G_\infty,b_\infty)\in\mathfrak K$. Then:
\begin{enumerate}[label=\textup{(\alph*)},leftmargin=*]
\item $h/(mR_0)\to0$, $(\alpha_r+h)/R_0\to0$ and $R_0\to0$.
\item Eventually the function $\Delta(\cdot,\theta)$ has exactly one zero $q_c(\theta)$ with
$|q_c(\theta)+\frac12b_1|\le\frac18$, $q_c-q_*\to0$ in $C^{K_0-3}$, where $q_*$ is the
function of Lemma~\textup{\ref{lem:wl-W}(b)} for the normalized data of the triple with the
same index \textup{(}it converges to that of the limit data\textup{)}, and
$k_c(\theta)=\partial_q\Delta(q_c(\theta),\theta)$ satisfies
$\pi^2\kappa^2\le k_c\le9\pi^2$; $q_c$ and $k_c$ are bounded in $C^{K_0-3}$.
\item Eventually, for every $(\hat q,\hat\varphi,\mathsf w)\in\mathfrak B$ there is the link of
Lemma~\textup{\ref{lem:wl-link}} with the beginning angles $(q_c(\theta)+R_0\hat q,\theta)$,
the end angle $q^+=q+mR_0\hat\varphi$ and the beginning momentum $j=j_0+h\mathsf p$, and
\begin{equation}\label{eq:wl-chart}
\begin{aligned}
 \hat u&=\mathsf n\,\hat\varphi+o(1),&\hat q^+&=\hat q+m\hat\varphi+o(m),\\
 \hat u^+&=\hat u+m\,k_c(\theta)\,(\hat q+m\hat\varphi)+o(m),&\mathsf w^+&=\mathsf w+o(m),
\end{aligned}
\end{equation}
where $o(1)$ denotes functions on $\mathfrak B$ whose norms in $C^{14}(\mathfrak B)$ tend to
zero, and $o(m)$ denotes $m$ times such functions.
\end{enumerate}
\end{lemma}

\begin{proof}
Along the sequence $g-g_0\to0$: by Proposition~\ref{prop:wl-cycles}(a) and (T1),
$g=g_{\mathrm{cyc}}(1)$ differs from $g_0$ by an absolute term $O(\epsilon)$ and by at most
$\varrho_r^{1/2}$. Further $j_0-j^\circ\to0$: by (T3) the function $\mathsf f_j(0,\cdot)$ is
$\varrho_r$-close in $C^{K_0}$ to the absolute function $\mathsf f^0_j(0,\cdot)$, whose zero
depends continuously on $g$, is nondegenerate, and is equal to $j^\circ$ for $g=g_0$. Hence
$\mathfrak e\to0$ for the links under consideration.

(a) We have $h/m=\sqrt{\alpha_r+h^2}\le\sqrt{\alpha_r}+h$, and by (T2)
$(\sqrt{\alpha_r}+h)/R_0\le e^{-0.4/\varrho_r}\varrho_r^{-4}+\sqrt h\to0$; similarly
$(\alpha_r+h)/R_0\to0$.

(b) By Lemma~\ref{lem:wl-link}(d) and (T1), $\Delta=-\partial_q\mathcal W+o(1)$ in
$C^{K_0-2}$, and $\mathcal W$ converges with its derivatives to the function $\mathcal
W_\infty$ of the limit data. Lemma~\ref{lem:wl-W}(b) and the implicit function theorem give
the assertions.

(c) It suffices to prove the assertions along every subsequence on which one of the following
two cases holds for all indices: (i) $h\le e^{-0.25/\varrho_r}$; (ii) $h>e^{-0.25/\varrho_r}$.
In the case (i) $\sqrt h\le e^{-0.125/\varrho_r}=o(\varrho_r^4)$, so $R_0=\varrho_r^4(1+o(1))$
and $|\varphi|\le3\varrho_r^4$. In the case (ii) $\alpha_r<e^{-0.8/\varrho_r}<h^{3.2}$ and
$\|\mathsf f_{\varphi\varphi}\|_{C^{K_0}}<e^{-0.75/\varrho_r}<h^3$ by (T2), so $m\to1$ and
$\mathsf n\to0$.

The link exists eventually by Lemma~\ref{lem:wl-link}: $|\varphi|\le2R_0\le\varphi_0$, and
the equation $j^+=j+h^2\partial_\theta\mathsf R(q,\theta,q^+,j^+)$, which follows from
Lemma~\ref{lem:wl-link}(c), has a unique solution $j^+=j+O(h^2)$ by the contraction principle.
We write the relations of Lemma~\ref{lem:wl-link}(c) as
\[
 u=\mathsf f_\varphi(\varphi,j^+)+h^2F_-,\quad u^+=\mathsf f_\varphi(\varphi,j^+)+h^2F_+,\quad
 \theta^+-\theta=-\mathsf f_j(\varphi,j^+)-h^2\partial_{j^+}\mathsf R .
\]
By Lemma~\ref{lem:wl-link}(d), since $\partial_{q^+}F_-$ and $\partial_qF_+$ tend to zero and
the derivatives in $j^+$ are bounded, while $j^+-j_0=O(h)$,
\begin{equation}\label{eq:wl-off}
 F_--F_0(q,\theta)=o(1)\,\varphi+O(h),\qquad F_+-F_0(q^+,\theta)=\Delta(q^+,\theta)+o(1)\,
 \varphi+O(h),
\end{equation}
with the derivatives. In the variables $(\hat q,\hat\varphi,\mathsf w)$ every derivative with
respect to $\hat q$ or $\hat\varphi$ brings the factor $R_0$ or $mR_0$, and every derivative
with respect to $\mathsf p$ the factor $h$; the functions $F_\pm$ and
$\partial\mathsf R=(\partial_\theta\mathsf R,\partial_{j^+}\mathsf R)$ are bounded in $C^{K_0-3}$
uniformly along the sequence by Lemma~\ref{lem:wl-link}(d) and (T1), the function $q_c$ by
(b), and $u_0$, $\mathsf f_j$ by (T3).
Hence it suffices to estimate the functions themselves, and to check that the derivatives of
the terms which contain $\mathsf f_{\varphi\varphi}$ obey the same bounds; this is done below.

\emph{The row for $\hat u$.} We have
\[
 u-u_0(j)-h^2F_0=\int_0^\varphi\mathsf f_{\varphi\varphi}(\varphi',j^+)\,d\varphi'
 +\bigl(u_0(j^+)-u_0(j)\bigr)+h^2\bigl(F_--F_0\bigr).
\]
By Lemma~\ref{lem:wl-free}(d) and (T3), $\partial_ju_0(j)=O(\alpha_r)+O(|j-j_0|)=O(\alpha_r+h)$,
and $j^+-j=O(h^2)$; so the second term is $O(h^2(\alpha_r+h))$, and after the multiplication
by $m/(h^2R_0)$ it is $o(m)$ by (a). By \eqref{eq:wl-off} the third term gives
$\frac m{R_0}(o(1)mR_0\hat\varphi+O(h))=o(m)$. The first term gives
\[
 \frac m{h^2R_0}\int_0^{mR_0\hat\varphi}\mathsf f_{\varphi\varphi}(\varphi',j^+)\,d\varphi'
 =\frac{m^2}{h^2}\int_0^{\hat\varphi}\mathsf f_{\varphi\varphi}(mR_0t,j^+)\,dt .
\]
In the case (i) we have $|mR_0t|\le3\varrho_r^4$ and $|j^+-j_0|\le Ch$, so by (T2) the
logarithm of $\mathsf f_{\varphi\varphi}$ differs from $\log\alpha_r$ by at most
$\varrho_r^{-2}(3\varrho_r^4+Ch)\to0$, and the $k$-th derivative of
$\mathsf f_{\varphi\varphi}(mR_0t,j_0+h\mathsf p')$ with respect to $(t,\mathsf p')$ is bounded by
$(3\varrho_r^4+h)^k\varrho_r^{-2k}\mathsf f_{\varphi\varphi}$; since $m^2\alpha_r/h^2=\mathsf n$,
the expression is $\mathsf n\hat\varphi\,(1+o(1))$ with the derivatives. In the case (ii)
$m^2/h^2\le h^{-2}$, and the integrand is less than $h^3$ with the derivatives, so the
expression is $o(1)$, and so is $\mathsf n\hat\varphi$. This proves the first relation of
\eqref{eq:wl-chart}.

\emph{The rows for $\hat q^+$ and $\mathsf w^+$.} We have
$\mathsf f_j(\varphi,j^+)=\mathsf f_j(\varphi,j_0)+O(h)$, since the derivatives of $\mathsf f_j$
are bounded, $h^2\partial_{j^+}\mathsf R=O(h^2)$ by Lemma~\ref{lem:wl-link}(d) and (T1), and
$\mathsf f_j(\varphi,j_0)=\int_0^\varphi\mathsf f_{j\varphi}(\varphi',j_0)\,
d\varphi'$, since $\mathsf f_j(0,j_0)=0$. By Lemma~\ref{lem:wl-free}(d),
$\mathsf f_{j\varphi}(0,j_0)=\partial_ju_0(j_0)=O(\alpha_r)$. In the case (i), by (T2),
$|\mathsf f_{j\varphi\varphi}|=|\partial_j\mathsf f_{\varphi\varphi}|\le\varrho_r^{-2}\mathsf
f_{\varphi\varphi}\le2\varrho_r^{-2}\alpha_r$ on the interval of integration, so
$\mathsf f_{j\varphi}(\varphi',j_0)=O(\alpha_r)$ there; in the case (ii)
$\mathsf f_{j\varphi}(\varphi',j_0)=O(\alpha_r)+O(e^{-0.75/\varrho_r})=o(h^2)$. In both cases
\begin{equation}\label{eq:wl-shift}
 \theta^+-\theta=O(h)+mR_0\hat\varphi\,E_1,\qquad E_1=O(\alpha_r)\ \text{in the case (i)},\quad
 E_1=o(h^2)\ \text{in the case (ii)},
\end{equation}
and therefore $\theta^+-\theta=o(mR_0)$ by (a). Hence
$\hat q^+=\hat q+m\hat\varphi+(q_c(\theta)-q_c(\theta^+))/R_0=\hat q+m\hat\varphi+o(m)$.
Further $\mathsf p^+-\mathsf p=(j^+-j)/h=h\,\partial_\theta\mathsf R=O(h)=o(m)$, because
$h/m\to0$.

\emph{The row for $\hat u^+$.} The term $\mathsf f_\varphi(\varphi,j^+)$ cancels exactly in the
difference $u^+-u=h^2(F_+-F_-)$. Hence
\[
 \hat u^+-\hat u=\frac m{R_0}\Bigl(F_+-F_--F_0(q^+,\theta^+)+F_0(q,\theta)\Bigr)
 -\frac m{h^2R_0}\bigl(u_0(j^+)-u_0(j)\bigr).
\]
The last term is $o(m)$, as above. By \eqref{eq:wl-off} the expression in the brackets is
$\Delta(q^+,\theta)+F_0(q^+,\theta)-F_0(q^+,\theta^+)+o(1)\varphi+O(h)$, and
$F_0(q^+,\theta)-F_0(q^+,\theta^+)=o(mR_0)$. Finally, by the Taylor formula,
$\Delta(q^+,\theta)=k_c(\theta)R_0(\hat q+m\hat\varphi)+O(R_0^2)$, since
$q^+-q_c(\theta)=R_0(\hat q+m\hat\varphi)$ and $\Delta(q_c(\theta),\theta)=0$. Since $R_0\to0$,
this gives the third relation of \eqref{eq:wl-chart}. Note that the exact value of $\hat u$
is kept in it: its error $o(1)$ may be large compared with $m$.
\end{proof}

\subsection{Inversion without dividing by the multiplier}\label{ss:wl-inversion}
The relations \eqref{eq:wl-chart} describe a map of the mixed data, not a map of the
section; moreover, for $m\to1$ the limit relation is degenerate, and for $m\to0$ its
multipliers tend to one. We now pass to coordinates in which the relation has a uniform form
for all $m\in(0,1)$. For $k>0$ and $m\in[0,1]$, $\mathsf n=1-m^2$, let
\[
 \Pi_\pm=\frac{mk\pm\sqrt{m^2k^2+4\mathsf nk}}2,\qquad\Pi_0=\Pi_+-\Pi_-,\qquad
 \lambda_c=1-\frac{mk}{\Pi_+}=\frac{\mathsf nk}{\Pi_+^2},
\]
the roots of $\Pi^2-mk\Pi-\mathsf nk=0$; thus $\Pi_++\Pi_-=mk$ and $\Pi_+\Pi_-=-\mathsf nk$,
and $\lambda_c=-\Pi_-/\Pi_+$. Since $\Pi_0^2=4k+m^2k(k-4)\ge\min(4k,k^2)$ and
$mk\le\Pi_+\le mk+\sqrt k$, for $k\in[\pi^2\kappa^2,9\pi^2]$ we have, with absolute
constants $c_\lambda>0$ and $C_k$,
\begin{equation}\label{eq:wl-lambda}
 \Pi_0\ge\min(2\sqrt k,k),\qquad\Pi_+\ge\tfrac12\Pi_0,\qquad0\le\lambda_c\le1-c_\lambda m,
 \qquad|\partial_k^j\lambda_c|\le C_jm\quad(j\ge1),
\end{equation}
where $c_\lambda=\pi\kappa/(\pi\kappa+1)$; the last bound holds because $\lambda_c$ is a smooth
function of $(m,k)$ which equals $1$ for $m=0$. In the setting of Lemma~\ref{lem:wl-chart} we
take $k=k_c(\theta)$, so that $\Pi_\pm$, $\Pi_0$, $\lambda_c$ are functions of $\theta$, and we
define the coordinates $(\xi_s,\xi_u)$ of the beginning of a link and
$(\xi_s^+,\xi_u^+)$ of its end by
\[
 (\hat q,\hat u)=\xi_s\,(1,\Pi_-(\theta))+\xi_u\,(1,\Pi_+(\theta)),\qquad
 (\hat q^+,\hat u^+)=\xi^+_s\,(1,\Pi_-(\theta^+))+\xi^+_u\,(1,\Pi_+(\theta^+)).
\]

\begin{lemma}[inversion]\label{lem:wl-inversion}
In the setting of Lemma~\textup{\ref{lem:wl-chart}} there is an absolute $\rho_2>0$ such that
eventually the following holds. Let
$\mathfrak B'=\{|\xi_s|\le\rho_2,\ |\xi^+_u|\le\rho_2,\ \theta\in\T^{l-1},\ |\mathsf p|\le\mathsf
p_1+1\}$.
\begin{enumerate}[label=\textup{(\alph*)},leftmargin=*]
\item The map $(\hat q,\hat\varphi,\mathsf w)\mapsto(\xi_s,\xi_u^+,\mathsf w)$ is a
diffeomorphism of an open subset of\/ $\mathfrak B$ onto a set which contains\/ $\mathfrak
B'$, and its inverse is bounded in $C^{14}$ uniformly along the sequence. On $\mathfrak B'$
\[
 |\hat q|+|\hat\varphi|\le C_{\rm abs}\,(|\xi_s|+|\xi_u^+|)+o(1).
\]
\item On $\mathfrak B'$, as functions of $(\xi_s,\xi^+_u,\mathsf w)$,
\begin{equation}\label{eq:wl-diag}
 \xi^+_s=\lambda_c(\theta)\,\xi_s+m\,E_s,\qquad\xi_u=\lambda_c(\theta)\,\xi^+_u+m\,E_u,\qquad
 \mathsf w^+=\mathsf w+m\,E_c,
\end{equation}
where the norms of $E_s,E_u,E_c$ in $C^{13}(\mathfrak B')$ tend to zero.
\end{enumerate}
\end{lemma}

\begin{proof}
\emph{The linear model.} Consider first the relations \eqref{eq:wl-chart} without the
remainders and with the frame at the end frozen, $\theta^+=\theta$:
\[
 \hat u=\mathsf n\hat\varphi,\qquad\hat q^+=\hat q+m\hat\varphi,\qquad\hat u^+=\hat
 u+mk\,\hat q^+ .
\]
Since $\xi_s=(\Pi_+\hat q-\hat u)/\Pi_0$ and $\xi_u=(\hat u-\Pi_-\hat q)/\Pi_0$, and the same at
the end, we get
\[
 \Pi_0\,\xi_s=\Pi_+\hat q-\mathsf n\hat\varphi,\qquad
 \Pi_0\,\xi^+_u=\hat u^+-\Pi_-\hat q^+=\mathsf n\hat\varphi+\Pi_+\hat q^+
 =\Pi_+\hat q+(\mathsf n+m\Pi_+)\hat\varphi ,
\]
because $mk-\Pi_-=\Pi_+$. The determinant of this linear map of $(\hat q,\hat\varphi)$ is
$\Pi_+(2\mathsf n+m\Pi_+)/\Pi_0^2$, and $2\mathsf n+m\Pi_+\ge2(1-m^2)+m^2k\ge\min(2,k)$; so it
is bounded away from zero by an absolute constant for all $m\in[0,1]$, and its inverse is
bounded. Further,
\[
 \Pi_0\,\xi^+_s=\Pi_+\hat q^+-\hat u^+=-\Pi_-\hat q^+-\mathsf n\hat\varphi
 =-\Pi_-\hat q-(m\Pi_-+\mathsf n)\hat\varphi,
\]
and $\lambda_c\Pi_0\xi_s=-\Pi_-\hat q+(\Pi_-/\Pi_+)\mathsf n\hat\varphi$; the coefficients of
$\hat\varphi$ coincide, because $\mathsf n\Pi_-+(m\Pi_-+\mathsf n)\Pi_+=\mathsf
n(\Pi_-+\Pi_+)-m\mathsf nk=0$. Thus $\xi_s^+=\lambda_c\xi_s$, and in the same way
$\xi_u=\lambda_c\xi^+_u$. These identities are polynomial after the multiplication by the
denominators, which are bounded away from zero, and they hold also for $\mathsf n=0$, when
$\lambda_c=0$.

\emph{The remainders.} Let now $\hat u=\mathsf n\hat\varphi+\mathsf e_0$, and let the other two
relations of the model hold exactly. Then the computation above gives
\[
 \xi^+_s-\lambda_c\xi_s=-\frac{(1-\lambda_c)\,\mathsf e_0}{\Pi_0},\qquad
 \xi_u-\lambda_c\xi^+_u=\frac{(1-\lambda_c)\,\mathsf e_0}{\Pi_0},
\]
and $1-\lambda_c=mk/\Pi_+\le C_{\rm abs}m$. Since $\mathsf e_0=o(1)$ by \eqref{eq:wl-chart}, its
contribution to both differences is $m\,o(1)$, together with the derivatives; here it is
essential that the same $\mathsf e_0$ enters $\hat u$ and, through the exact $\hat u$ in the third
relation of \eqref{eq:wl-chart}, $\hat u^+$. The remainders $o(m)$ of the second and the third
relation contribute $o(m)$ as well. Finally, the frame at the end is taken at $\theta^+$, and
$\theta^+-\theta=o(mR_0)$ by \eqref{eq:wl-shift}, so the change of the frame changes
$(\xi^+_s,\xi^+_u)$ by $o(m)$, since $(\hat q^+,\hat u^+)$ is bounded on $\mathfrak B$. Thus
$\xi^+_s-\lambda_c\xi_s$ and $\xi_u-\lambda_c\xi^+_u$ are $m\,o(1)$ in $C^{14}(\mathfrak B)$, as
functions of $(\hat q,\hat\varphi,\mathsf w)$, and so is $\mathsf w^+-\mathsf w$.

The map $(\hat q,\hat\varphi,\mathsf w)\mapsto(\xi_s,\xi^+_u,\mathsf w)$ differs from the linear
map above (with the identity on $\mathsf w$) by $o(1)$ in $C^{14}(\mathfrak B)$. A map which is
close in $C^1$ to a linear isomorphism with an absolutely bounded inverse is a diffeomorphism
onto an image which contains the image of a slightly smaller box; this gives (a), with an
absolute $\rho_2$, and the bound for $(\hat q,\hat\varphi)$ follows from the inverse of the
linear map. Composing the functions of the previous paragraph with the inverse map we obtain
(b).
\end{proof}

No division by $\lambda_c$, nor by $\mathsf n$, occurs: for $m$ near one the relation
\eqref{eq:wl-diag} is a strong contraction in the mixed sense, and for small $m$ the
remainders are small compared with the gap $1-\lambda_c\ge c_\lambda m$.

\subsection{The inner graph and the normal lines}\label{ss:wl-graph}
Relations of the form \eqref{eq:wl-diag} define a dynamics in the mixed sense. The next lemma
is the analogue of Theorem~\ref{thm:maps} for them.

\begin{lemma}[graph of a mixed relation]\label{lem:wl-mixed}
Let $k\ge1$, $N\ge1$, $c_{\ast}\in(0,1]$, $C_1\ge1$ and $\rho>0$. There are $\vartheta_0>0$ and
$C'$, depending only on $k$, $c_{\ast}$, $C_1$ and $\rho$ and not on the dimension $N$, with the
following property; the space $\R^N$ is taken with the maximum norm. Let $0<m\le1$, let
$\lambda:\R^N\to[0,1-c_{\ast}m]$ be a function of class $C^{k+1}$ with $\|D\lambda\|_{C^k}\le C_1m$,
and let $E=(E_s,E_u,E_c):\R^N\times[-\rho,\rho]^2\to\R\times\R\times\R^N$ be of class
$C^{k+1}$ with $\|E\|_{C^{k+1}}\le\vartheta\le\vartheta_0$. A sequence
$(\xi_{s,i},\xi_{u,i},\mathsf w_i)_{i\in\mathsf I}$, where $\mathsf I\subset\Z$ is an interval
and $|\xi_{s,i}|,|\xi_{u,i}|\le\rho$, is an \emph{orbit} if
\begin{equation}\label{eq:wl-mixed}
 \xi_{s,i+1}=\lambda(\mathsf w_i)\,\xi_{s,i}+mE_s,\qquad
 \xi_{u,i}=\lambda(\mathsf w_i)\,\xi_{u,i+1}+mE_u,\qquad\mathsf w_{i+1}=\mathsf w_i+mE_c,
\end{equation}
with $E=E(\mathsf w_i,\xi_{s,i},\xi_{u,i+1})$, whenever $i,i+1\in\mathsf I$. Then:
\begin{enumerate}[label=\textup{(\alph*)},leftmargin=*]
\item For every $\mathsf w_0\in\R^N$ there is exactly one orbit indexed by $\Z$ with the
given $\mathsf w_0$; it satisfies $|\xi_{s,i}|,|\xi_{u,i}|\le\vartheta/c_{\ast}$. We put
$\Xi(\mathsf w_0)=(\xi_{s,0},\xi_{u,0})$.
\item $\Xi$ is of class $C^k$ and $\|\Xi\|_{C^k}\le C'\vartheta$. The orbit of a point of the
graph of\/ $\Xi$ lies on the graph. If\/ $\lambda$ and $E$ are periodic in some of the
coordinates of $\mathsf w$, so is $\Xi$.
\item Let $(\Xi(\mathsf w_i),\mathsf w_i)_{i\in\Z}$ be an orbit. For every $\delta\in\R$ the
linearization of \eqref{eq:wl-mixed} along it has exactly one solution
$(\delta\xi_{s,i},\delta\xi_{u,i},\delta\mathsf w_i)_{i\ge0}$ with $\delta\xi_{s,0}=\delta$ and
$\sup_{i\ge0}e^{c_{\ast}mi/4}|(\delta\xi_{s,i},\delta\xi_{u,i},\delta\mathsf w_i)|<\infty$. It
satisfies $|(\delta\xi_{s,i},\delta\xi_{u,i},\delta\mathsf w_i)|\le2|\delta|e^{-c_{\ast}mi/2}$,
$|\delta\xi_{s,1}|\le(1-\frac12c_{\ast}m)|\delta|$ and
$|\delta\xi_{u,0}|+|\delta\mathsf w_0|\le C'\vartheta|\delta|$. The same holds for the
solutions indexed by $i\le0$ with $\delta\xi_{u,0}=\delta$ given: they decay as
$i\to-\infty$, $|\delta\xi_{u,-1}|\le(1-\frac12c_{\ast}m)|\delta|$ and
$|\delta\xi_{s,0}|+|\delta\mathsf w_0|\le C'\vartheta|\delta|$.
\end{enumerate}
\end{lemma}

\begin{proof}
For a sequence $(\mathsf w_i)$ let $\Lambda_{i,j}=\prod_{j\le n<i}\lambda(\mathsf w_n)$ for
$j\le i$; then $0\le\Lambda_{i,j}\le(1-c_{\ast}m)^{i-j}\le e^{-c_{\ast}m(i-j)}$. A sequence indexed by $\Z$
with bounded $(\xi_{s,i},\xi_{u,i})$ is an orbit with the given $\mathsf w_0$ if and only if
\[
 \xi_{s,i}=m\sum_{j<i}\Lambda_{i,j+1}E_s(j),\qquad\xi_{u,i}=m\sum_{j\ge i}\Lambda_{j,i}E_u(j),
 \qquad\mathsf w_i=\mathsf w_0\pm m\sum E_c(j),
\]
where $E(j)=E(\mathsf w_j,\xi_{s,j},\xi_{u,j+1})$ and the last sum is over $0\le j<i$ for $i>0$,
with the sign $+$, and over $i\le j<0$ for $i<0$, with the sign $-$. Indeed, the first two
formulas follow from \eqref{eq:wl-mixed} by iteration, because the homogeneous terms
$\Lambda_{i,j}\xi_{s,j}$ tend to zero as $j\to-\infty$, and similarly for $\xi_u$; and
conversely they imply \eqref{eq:wl-mixed}, since $\Lambda_{j,i}=\lambda(\mathsf
w_i)\Lambda_{j,i+1}$. Let $\gamma=c_{\ast}/(4(k+3))$, and for $\gamma\le\varrho'\le(k+3)\gamma$ let
$\mathfrak X_{\varrho'}$ be the space of the sequences with the norm
$\sup_ie^{-\varrho'm|i|}|\cdot|$. Since $\sum_{n\ge0}m(1-c_{\ast}m)^n=1/c_{\ast}$, the right-hand side
maps the set $\{|\xi_{s,i}|,|\xi_{u,i}|\le\vartheta/c_{\ast}\}$ into itself if
$\vartheta_0\le c_{\ast}\rho$. Its Lipschitz constant in $\mathfrak X_{\varrho'}$ is estimated as
in the proof of Theorem~\ref{thm:maps}: the sums with the factors $\Lambda$ have the norms at
most $m\sum_ne^{-(c_{\ast}-\varrho')mn}e^{\varrho'm}\le8/c_{\ast}$, the sum for $\mathsf w$ has the
norm at most $1/\varrho'$, and $E$ is Lipschitz with the constant $\vartheta$. In addition the
factors $\Lambda$ depend on $\mathsf w$:
$|\Lambda_{i,j}(\mathsf w)-\Lambda_{i,j}(\mathsf w')|\le(i-j)C_1m\,e^{-c_{\ast}m(i-j-1)}
\sup_{j\le n<i}|\mathsf w_n-\mathsf w'_n|$, and since $|E|\le\vartheta$ this contributes at most
$C_1\vartheta\,m^2\sum_nn\,e^{-(c_{\ast}-\varrho')m(n-1)}\le100C_1\vartheta/c_{\ast}^2$. Hence for small
$\vartheta_0$ the map is a contraction with the constant $\frac14$ in all the spaces
$\mathfrak X_{\varrho'}$. An orbit with $|\xi|\le\rho$ satisfies $|\mathsf w_i-\mathsf w_0|\le
m|i|\vartheta$, so it belongs to $\mathfrak X_\gamma$; this gives (a). The invariance and the
periodicity follow from the uniqueness, as in Theorem~\ref{thm:graph}(b),(d). The smoothness
and the bounds for the derivatives are proved as in Theorem~\ref{thm:graph}(c), with the
spaces $\mathfrak X_{j\gamma}$ for the derivatives of order $j$; the derivatives of the
components $\xi$ are $O(\vartheta)$, because every term of their equations contains a factor
$E$ or a derivative of $E$.

(c) The linearization has the form \eqref{eq:wl-mixed} with $E$ replaced by functions which
are linear in $(\delta\xi_{s,i},\delta\xi_{u,i+1},\delta\mathsf w_i)$ with coefficients
$O(\vartheta(1+C_1/c_{\ast}))$; the term $(D\lambda\,\delta\mathsf w_i)\,\xi_{s,i}$ is of this form,
because $|D\lambda|\le C_1m$ and $|\xi_{s,i}|\le\vartheta/c_{\ast}$. We solve it in the spaces of the
sequences $(\cdot)_{i\ge0}$ with the norms $\sup_ie^{\varrho''mi}|\cdot|$,
$\varrho''\in\{\frac14c_{\ast},\frac12c_{\ast}\}$, by the formulas
\[
 \delta\xi_{s,i}=\Lambda_{i,0}\,\delta+m\sum_{0\le j<i}\Lambda_{i,j+1}\mathfrak E_s(j),\qquad
 \delta\xi_{u,i}=m\sum_{j\ge i}\Lambda_{j,i}\mathfrak E_u(j),\qquad
 \delta\mathsf w_i=-m\sum_{j\ge i}\mathfrak E_c(j).
\]
The three operators have norms at most $8/c_{\ast}$, $2/c_{\ast}$ and $2/\varrho''$, and
$|\Lambda_{i,0}\delta|\le e^{-c_{\ast}mi}|\delta|$; for small $\vartheta_0$ we get a contraction
with the constant $\frac14$, whose fixed point has the norm at most $\frac43|\delta|$ for
$\varrho''=\frac12c_{\ast}$ and is the same for both weights. The bounds for
$\delta\xi_{u,0}$, $\delta\mathsf w_0$ and $\delta\xi_{s,1}$ follow from the formulas. The case
$i\le0$ is symmetric. None of the estimates involves the dimension $N$.
\end{proof}

\begin{proposition}[the inner graph]\label{prop:wl-graph}
In the setting of Lemma~\textup{\ref{lem:wl-chart}}, eventually:
\begin{enumerate}[label=\textup{(\alph*)},leftmargin=*]
\item There is a function $\Xi=(\Xi_s,\Xi_u)$ of class $C^{12}$ on
$\T^{l-1}\times\{|\mathsf p|\le\mathsf p_1+\frac12\}$, with $\|\Xi\|_{C^{12}}\to0$, such that the
set\/ $\mathcal G_P$ of the points of\/ $\Sigma_+$ in the level $g$ with
$(\xi_s,\xi_u)=\Xi(\mathsf w)$ has the following properties: the return map $\mathcal R_+$ maps
the part of\/ $\mathcal G_P$ with $|\mathsf p|\le\mathsf p_1+\frac14$ into\/ $\mathcal G_P$, and
in the coordinate $\mathsf w$ its restriction is a map $\mathcal P_{\mathcal G}$ of class
$C^{12}$ with $\|\mathcal P_{\mathcal G}-\id\|_{C^{12}}=o(m)$.
\item Every orbit $(\mathfrak p_i)_{i\in\Z}$ of\/ $\mathcal R_+$ with\/
$|\mathsf p|\le\mathsf p_1+\frac14$ whose consecutive points are joined by links of
Lemma~\textup{\ref{lem:wl-chart}(c)} with the data $(\xi_s,\xi_u^+,\mathsf w)$ in the set\/
$\mathfrak B'$ of Lemma~\textup{\ref{lem:wl-inversion}} lies on $\mathcal G_P$.
\item On $\mathcal G_P$ the functions $\hat q$, $\hat u$, $\hat\varphi$ of $\mathsf w$ are $o(1)$
in $C^{12}$; in particular $\varphi=mR_0\,o(1)$.
\item Let $(\mathsf w_i)_{i\ge0}$ be an orbit of\/ $\mathcal P_{\mathcal G}$ in
$\{|\mathsf p|\le\mathsf p_1+\frac14\}$, and $\mathfrak p_0$ the point of\/ $\mathcal G_P$ over
$\mathsf w_0$. There is a line $N^s(\mathfrak p_0)$ in the tangent space of the level section
$\Sigma_+\cap\{g\}$ at $\mathfrak p_0$, transverse to $\mathcal G_P$, whose vectors $\zeta$ satisfy
$|D\mathcal R_+^i\zeta|\le C_\nu e^{-c_\lambda mi/2}|\zeta|$ \textup{(}with a constant
$C_\nu$ depending on the element of the sequence\textup{)}. For a backward orbit there is,
in the same way, a line $N^u(\mathfrak p_0)$ whose vectors decay under $D\mathcal R_+^{-i}$; and
$N^s(\mathfrak p_0)$, $N^u(\mathfrak p_0)$ and $T_{\mathfrak p_0}\mathcal G_P$ span the tangent space of the
level section. At a fixed point both lines are invariant, with multipliers of modulus less
than one and greater than one, respectively.
\end{enumerate}
\end{proposition}

The graph and the normal lines, together with the step and the window of
Sections~\ref{ss:wl-step} and~\ref{ss:wl-windows}, are shown in Figure~\ref{fig:inner-graph}.

\input{figures/fig-inner-graph}

\begin{proof}
Let $\chi_1(\mathsf p)$ be a smooth function equal to one for $|\mathsf p|\le\mathsf p_1+\frac14$
and to zero for $|\mathsf p|\ge\mathsf p_1+\frac12$, and replace $E$ in \eqref{eq:wl-diag} by
$\chi_1E$, extended by zero; the norm in $C^{13}$ is multiplied by an absolute constant. We
apply Lemma~\ref{lem:wl-mixed} with $k=12$, $N=2(l-1)$ (the lift of $\theta$ and $\mathsf p$),
$c_{\ast}=c_\lambda$, $\lambda=\lambda_c$ and $\rho=\rho_2$; its hypotheses hold eventually by
\eqref{eq:wl-lambda} and Lemma~\ref{lem:wl-inversion}(b). By Lemma~\ref{lem:wl-link}(b) and
Lemma~\ref{lem:wl-inversion}(a), for every element of the sequence the coordinates
$(\xi_s,\xi_u^+,\mathsf w)$ parametrize the graph of $\mathcal R_+$ over the corresponding
region, and a sequence of points with\/ $|\mathsf p|\le\mathsf p_1+\frac14$ whose consecutive
points are joined by such links is the same as an orbit of \eqref{eq:wl-diag}: the coordinates
of the end of a link are computed by the same formulas as those of the beginning of the next
link.
Lemma~\ref{lem:wl-mixed}(a),(b) gives the graph, its invariance and (b). On the graph the map
$\mathsf w\mapsto\mathsf w^+$ is obtained from the equation $\mathsf w^+=\mathsf
w+mE_c(\mathsf w,\Xi_s(\mathsf w),\Xi_u(\mathsf w^+))$, which is solved by the contraction
principle; this gives (a). By Lemma~\ref{lem:wl-inversion}(a), $(\hat q,\hat\varphi)$ are $o(1)$
on the graph, and so is $\hat u=\mathsf n\hat\varphi+o(1)$, with the derivatives; this is (c).

(d) For every element of the sequence the mixed coordinates are smooth coordinates on the
relevant part of\/ $\Sigma_+\cap\{g\}$, and the linearization of \eqref{eq:wl-diag} along an
orbit is the description of the derivatives $D\mathcal R_+$ in these coordinates. The solution
of Lemma~\ref{lem:wl-mixed}(c) with $\delta=1$ defines a tangent vector at $\mathfrak p_0$; its
component $\delta\xi_s=1$ while the vectors tangent to the graph have
$\delta\xi_s=D\Xi_s\,\delta\mathsf w$, and $|\delta\mathsf w_0|\le C'\vartheta$,
$\|D\Xi\|=o(1)$; so it is transverse to $\mathcal G_P$. Its images are the later terms of the
solution, which decay. The same applies to $N^u$, whose vectors have the dominant component
$\delta\xi_u$; hence the two lines and $T\mathcal G_P$ span the tangent space. At a fixed point
the image of the solution starting at the index $0$ is the solution starting at the index $1$,
so by the uniqueness the line is invariant, and its multiplier is $\delta\xi_{s,1}/\delta$, of
modulus at most $1-\frac12c_\lambda m$. For $N^u$ the same argument with the indices $0$
and $-1$ shows that the inverse of the derivative multiplies the vectors of the line by
$\delta\xi_{u,-1}/\delta$, of modulus at most $1-\frac12c_\lambda m$.
\end{proof}

\subsection{The exact step on the graph}\label{ss:wl-step}
For normalized data $(G,b)\in\mathfrak K$ let
\begin{equation}\label{eq:wl-K}
 \mathcal K_{G,b}(\theta,\mathsf p)=\tfrac12\,\mathsf p\cdot\mathsf M_\perp\mathsf p+\mathcal
 W_*(\theta),\qquad\theta\in\T^{l-1},\ \mathsf p\in\R^{l-1},
\end{equation}
with $\mathsf M_\perp$ of Section~\ref{ss:wl-links} and $\mathcal W_*$ of
Lemma~\ref{lem:wl-W}(b), both computed from $(G,b)$. Its Hamiltonian field with respect to the
form $d\mathsf p\wedge d\theta$ is $X_{\mathcal K}=(\mathsf M_\perp\mathsf p,-\nabla\mathcal
W_*(\theta))$, and it depends continuously on $(G,b)$ in every $C^k$ on compact sets.

\begin{proposition}[the step]\label{prop:wl-step}
In the setting of Lemma~\textup{\ref{lem:wl-chart}}, eventually there are diffeomorphisms
$\Phi_\nu$ of class $C^{10}$, defined on $\T^{l-1}\times\{|\mathsf p|<\mathsf p_1+\frac18\}$,
with $\|\Phi_\nu-\id\|_{C^{10}}\to0$, such that the maps
$\widetilde{\mathcal P}_\nu=\Phi_\nu^{-1}\circ\mathcal P_{\mathcal G}\circ\Phi_\nu$ are exact
with respect to the form $\mathsf p\cdot d\theta$, with single-valued primitives, and
\[
 h^{-1}\bigl\|\widetilde{\mathcal P}_\nu-\id-h\,X_{\mathcal K_\infty}\bigr\|_{C^6}\to0
 \qquad\text{on }\T^{l-1}\times\{|\mathsf p|\le\mathsf p_1\},
\]
where $\mathcal K_\infty=\mathcal K_{G_\infty,b_\infty}$. The same holds with $\mathcal
K_{G_\nu,b_\nu}$ in place of $\mathcal K_\infty$.
\end{proposition}

\begin{proof}
\emph{The increments.} On $\mathcal G_P$, by Lemma~\ref{lem:wl-link}(c),
$\theta^+-\theta=-\mathsf f_j(\varphi,j^+)-h^2\partial_{j^+}\mathsf R$ and
$\mathsf p^+-\mathsf p=(j^+-j)/h=h\,\partial_\theta\mathsf R(q,\theta,q^+,j^+)$. We write
\[
 -\mathsf f_j(\varphi,j^+)=-\mathsf f_j(\varphi,j_0)-\int_0^1\mathsf f_{jj}\bigl(\varphi,j_0+
 t(j^+-j_0)\bigr)\,dt\;(j^+-j_0),\qquad j^+-j_0=h\mathsf p+O(h^2).
\]
On the graph $\varphi=mR_0\hat\varphi$ with $\hat\varphi=o(1)$, so by the estimate preceding
\eqref{eq:wl-shift}, in the case (i) of the proof of Lemma~\ref{lem:wl-chart},
$|\mathsf f_j(\varphi,j_0)|/h\le C\,\frac mhR_0\alpha_r|\hat\varphi|\le CR_0\sqrt{\alpha_r}\to0$,
since
$m/h\le\alpha_r^{-1/2}$; in the case (ii) it is $mR_0\,o(h^2)/h\to0$. The derivatives obey the
same bounds. By (T3) and Lemma~\ref{lem:wl-free}(c), $-\mathsf f_{jj}$ converges, uniformly
for $\varphi\to0$, $j\to j^\circ$, $g\to g_0$, to
$-\partial_j\mathsf f^0_j(0,j^\circ)=\mathsf M_\perp+\widetilde{\mathsf K}_{ju}\partial_ju^0
=\mathsf M_\perp$, where the factor $-b_1/\widetilde{\mathsf K}_u=1$ at the limit point has
been used and the term with $\widetilde{\mathsf K}_j=0$ has dropped. By
Lemma~\ref{lem:wl-link}(d), $\partial_\theta\mathsf R=-\partial_\theta\mathcal
W(q,\theta)+o(1)$, and $q=q_c(\theta)+R_0\hat q=q_*(\theta)+o(1)$ on the graph, where
$\partial_q\mathcal W=0$; hence $\partial_\theta\mathcal W(q,\theta)=\nabla\mathcal
W_*(\theta)+o(1)$. Finally, $h\,\partial_{j^+}\mathsf R\to0$ in $C^{11}$, because
$\partial_{j^+}\mathsf R$ is bounded in $C^{12}$ uniformly along the sequence by
Lemma~\ref{lem:wl-link}(d) and (T1). Altogether, in $C^{11}$,
\begin{equation}\label{eq:wl-increments}
 \frac{\theta^+-\theta}h=\mathsf M_\perp^\infty\mathsf p+o(1),\qquad
 \frac{\mathsf p^+-\mathsf p}h=-\nabla\mathcal W_*^\infty(\theta)+o(1).
\end{equation}
Here the centre $j_0$ of the current level has been essential: replacing it by $j^\circ$ before
the division by $h$ would produce an error which is not small.

\emph{Exactness.} The return map $\mathcal R_+$ of the level section is exact with respect to
the form $u\,dq+j\cdot d\theta=p\cdot dy$: the pull-back of the form minus the form is the
differential of the integral of $\frac d{rA}v\,dX+p\cdot dy$ along the link, which is a
single-valued function of the beginning of the link. On $\mathcal G_P$, in the coordinates
$\mathsf w$,
\[
 q=q_c(\theta)+R_0\hat q,\qquad u=u_0(j)+h^2F_0(q,\theta)+\frac{h^2R_0}m\,\hat u,\qquad
 j=j_0+h\mathsf p ,
\]
so that
\[
 \frac1h\bigl(u\,dq+j\cdot d\theta\bigr)=\frac{u_0(j_0)}h\,dq+\frac{j_0}h\cdot d\theta+\mathsf
 p\cdot d\theta+\beta,\qquad
 \beta=\Bigl(\frac{u_0(j)-u_0(j_0)}h+hF_0+\frac{hR_0}m\,\hat u\Bigr)dq .
\]
The form $u_0(j_0)\,dq/h$ is exact, since $q$ is a single-valued function on the graph, and the
difference between the pull-back of the closed form $j_0\cdot d\theta/h$ under $\mathcal
P_{\mathcal G}$ and the form itself is the differential of the single-valued function
$j_0\cdot(\theta^+-\theta)/h$. Hence $\mathcal P_{\mathcal G}$ is exact with respect to
$\lambda_1=\mathsf p\cdot d\theta+\beta$, with a single-valued primitive. By
Lemma~\ref{lem:wl-free}(d) and (T3), $(u_0(j)-u_0(j_0))/h=O(\alpha_r+h)$; further $h\to0$,
$h/m\to0$, and $\hat u=o(1)$, $dq$ bounded on the graph. Thus $\beta\to0$ in $C^{11}$.

\emph{Reduction of the form.} For $0\le t\le1$ let $\lambda_t=\mathsf p\cdot d\theta+t\beta$.
Since $d\lambda_t=d\mathsf p\wedge d\theta+t\,d\beta$ is nondegenerate for small $\beta$, the
equation $\iota_{Y_t}d\lambda_t=-\beta$ defines vector fields $Y_t$ with
$\|Y_t\|_{C^{10}}\to0$; let $\Phi_t$ be their flow, defined on the indicated domain for large
$\nu$. By Cartan's formula
\[
 \frac d{dt}\Phi_t^*\lambda_t=\Phi_t^*\bigl(\iota_{Y_t}d\lambda_t+d\,\iota_{Y_t}\lambda_t+
 \beta\bigr)=d\bigl(\Phi_t^*(\lambda_t(Y_t))\bigr),
\]
so $\Phi_1^*\lambda_1=\mathsf p\cdot d\theta+d\psi$ with a single-valued function $\psi$. With
$\Phi_\nu=\Phi_1$, the map $\widetilde{\mathcal P}_\nu$ is exact with respect to $\mathsf
p\cdot d\theta$: if\/ $\mathcal P_{\mathcal G}^*\lambda_1-\lambda_1=dS_1$, then
$\widetilde{\mathcal P}_\nu^*(\mathsf p\cdot d\theta)-\mathsf p\cdot d\theta
=d\bigl(S_1\circ\Phi_1+\psi-\psi\circ\widetilde{\mathcal P}_\nu\bigr)$. Finally, if
$\mathcal P_{\mathcal G}=\id+h\,Y$ with $Y=X_{\mathcal K_\infty}+o(1)$ in $C^{11}$, then
$\widetilde{\mathcal P}_\nu=\id+h\,(D\Phi_1^{-1}\circ\Phi_1)\,(Y\circ\Phi_1)+O(h^2)$, which is
$\id+h\,(X_{\mathcal K_\infty}+o(1))$ in $C^6$, since $\Phi_1-\id\to0$ in $C^{10}$. The last
assertion holds because $\mathcal K_{G_\nu,b_\nu}\to\mathcal K_\infty$.
\end{proof}

\subsection{Hyperbolicity of the long rotations and their windows}\label{ss:wl-windows}

\begin{lemma}[the limit field]\label{lem:wl-limit-field}
After decreasing $\tau_{\mathrm a}$ \textup{(}absolutely\textup{)} there is an absolute number
$\mathsf p_1\ge1$ such that for every $(G,b)\in\mathfrak K$ the field $X_{\mathcal K_{G,b}}$ has
a hyperbolic equilibrium $O_{G,b}=(\theta^\circ,0)$, where $\theta^\circ$ is the point of
Lemma~\textup{\ref{lem:wl-W}(b)}, and an orbit $\Gamma_{G,b}$ homoclinic to $O_{G,b}$ which is
transverse in its level and lies in $\{|\mathsf p|\le\mathsf p_1-1\}$. For $l=2$ the field has
one degree of freedom and the transversality in the level is automatic.
\end{lemma}

\begin{proof}
For the diagonal data, $G=\diag(s)$, $b_\perp=0$, we have $\omega=0$, $\mathsf
M_\perp=\diag(s_2,\dots,s_l)$, $q_*=-\frac12b_1$, $\mathsf c_i=1$ for $i\ge2$, and
$\mathcal W_*(\theta)=\kappa^2\mathsf c_1+\sum_{i\ge2}\cos(2\pi\theta_i)$. With
$\theta_i=z_{*i}+\theta'_i$ the Hamiltonian is, up to a constant,
\[
 \sum_{i\ge2}\Bigl(\tfrac12\,s_i\mathsf p_i^2+s_i\cos(2\pi\theta'_i)\Bigr),
\]
the product of $l-1$ pendulums of Lemma~\ref{lem:pendulum-product}, with
$\hat s_i=s_i$ and $m_i=a_i=1$; each of them has the saddle $\theta'_i=0$, $\mathsf p_i=0$ with
the exponents $\pm2\pi$, and its separatrix loops satisfy $|\mathsf p_i|\le2$. For data in
$\mathfrak K$ the matrix $\mathsf M_\perp$ differs from $\diag(s_2,\dots,s_l)$ by at most
$3\tau_{\mathrm a}/b_-^2$, and by the proof of Lemma~\ref{lem:wl-W}(b) the function $\mathcal W_*$
differs in $C^2$ from $\kappa^2\mathsf c_1+\sum_{i\ge2}\cos(2\pi\theta_i)$ by at most
$C_{\rm abs}\tau_{\mathrm a}/(b_-\kappa^2)$; indeed $\theta_i+\omega_iq_*+\frac12b_i=\theta_i
+O(\tau_{\mathrm a}/b_-)$, because $q_*=-\frac12b_1+O(\tau_{\mathrm a}/(b_-\kappa^2))$. Hence on the compact set
$\{|\mathsf p|\le3\sqrt l\}$ the Hamiltonian $\mathcal K_{G,b}$ is a $C^2$-small
perturbation of the product of pendulums if\/ $\tau_{\mathrm a}$ is small. By
Lemmas~\ref{lem:pendulum-product} and~\ref{lem:loop-persist}, and by the compactness of the
interval of $b_1$, for small $\tau_{\mathrm a}$ the field has a hyperbolic equilibrium and a
homoclinic loop $\Gamma_{G,b}$ of it, transverse in the level: the continuation of the loop
of the pendulum of the pair $(\theta_2,\mathsf p_2)$ on which $\theta_2$ increases. By
Lemma~\ref{lem:loop-persist} this loop is locally unique, so it depends continuously on
$(G,b)\in\mathfrak K$. We take $\mathsf p_1=3\sqrt l+1$. The saddle is the critical point
$\theta^\circ$ of $\mathcal W_*$ near $z_*$, which is unique there; in fact
$\theta^\circ=y^\circ_\perp-\omega y^\circ_1=z_*$.
\end{proof}

We apply Proposition~\ref{prop:window} and Remark~\ref{rem:window}(1) to the compact family
of the fields $X_{\mathcal K_{G,b}}$, $(G,b)\in\mathfrak K$, with the loops $\Gamma_{G,b}$; the
fields depend continuously on $(G,b)$ in every $C^k$ on compact sets, and so do the loops.
After decreasing $\tau_{\mathrm a}$ \textup{(}absolutely\textup{)}, the condition
\ref{X3disc} holds on $\T^{l-1}\times\{|\mathsf p|<\mathsf p_1\}$, for points $a_0$ of the
loops which depend continuously on $(G,b)$. Indeed, for the product of pendulums of the proof
of Lemma~\ref{lem:wl-limit-field} the unstable and the stable manifold of the saddle are the
products of the separatrices, which lie in $\{|\mathsf p|\le2\sqrt{l-1}\}$; we fix a time and
a radius for the discs described after \ref{X3disc} for the product of pendulums, and for small
$\tau_{\mathrm a}$ the corresponding discs of the fields $X_{\mathcal K_{G,b}}$ are close to those
of the product, hence lie in $\{|\mathsf p|<\mathsf p_1\}$.
By Remark~\ref{rem:window}(1) every point of\/ $\mathfrak K$ has an open neighbourhood whose data
are served by one canonical window with a fixed box. By the compactness of\/ $\mathfrak K$
there are finitely many closed sets $\mathfrak F_1,\dots,\mathfrak F_N$ which cover\/
$\mathfrak K$, open sets $\mathfrak U_k\supset\mathfrak F_k$ and canonical windows with fixed
boxes such that the window with the index $k$ serves the data of\/ $\mathfrak U_k$; to every
$(G,b)\in\mathfrak K$ we assign one index $k$ with $(G,b)\in\mathfrak F_k$, and we call the
window with this index the window of $(G,b)$. There are absolute numbers $h_*>0$ and
$\vartheta_*>0$ and absolute constants $c$, $C$ and $\rho_O>0$ such that the following holds
for every map $f$ on $\T^{l-1}\times\{|\mathsf p|<\mathsf p_1\}$ which is exact with respect to
$\mathsf p\cdot d\theta$ with a single-valued primitive and satisfies $h\le h_*$ and\/
$\|h^{-1}(f-\id)-X_{\mathcal K_{G,b}}\|_{C^6}\le\vartheta_*$ for some $(G,b)\in\mathfrak K$:
the map $f$ has exactly one fixed point in the $\rho_O$-neighbourhood of $O_{G,b}$, this
point is hyperbolic, and in the window of $(G,b)$ the discs of
Proposition~\ref{prop:window}(b) are graphs over the box, for which the assertions
\textup{(c)--(e)} of that proposition hold with the constants $c$, $C$. Indeed, otherwise
there would be a sequence of maps with $h\to0$ and $\vartheta\to0$, each of which violates
one of these properties; passing to a subsequence along which $(G,b)$ converges and the index
$k$ of its window is constant, we get a limit in the closed set\/ $\mathfrak F_k\subset
\mathfrak U_k$, and we would contradict Proposition~\ref{prop:window} for sequences, applied in
the window with the index $k$. Let $C_X$ be the supremum of the norms of the derivatives of
the fields $X_{\mathcal K_{G,b}}$, $(G,b)\in\mathfrak K$, on $\T^{l-1}\times\{|\mathsf
p|\le\mathsf p_1\}$, in the norm used in $C^6$. Decreasing $h_*$, we also assume
$h_*(C_X+\vartheta_*)\le\frac12$. Then the multipliers of the fixed point of $f$ lie in the
disc $|\mu-1|\le\frac12$: at this point the derivative of $f$ is the unit matrix plus $h$ times
a matrix of norm at most $C_X+\vartheta_*$. We refer to these properties as the conclusions of
Proposition~\ref{prop:window}.

Similarly, let $C_\chi$ be the absolute factor by which the multiplication by the cut-off
function $\chi_1$ of the proof of Proposition~\ref{prop:wl-graph} increases the norm in
$C^{13}$. For $(G,b)\in\mathfrak K$ let
$k_{G,b}(\theta)=-\partial_q^2\mathcal W(q_*(\theta),\theta)$; by the proof of
Lemma~\ref{lem:wl-chart}(b) this is the limit of the functions $k_c$ of that lemma. By
\eqref{eq:wl-lambda} and the compactness of\/ $\mathfrak K$ there is an absolute constant
$C_1$ such that\/ $\|D(\lambda_c\circ k)\|_{C^{12}}\le C_1m$ for all $m\in(0,1]$ and for every
function $k$ on $\T^{l-1}$ with values in $[\pi^2\kappa^2,9\pi^2]$ whose distance in $C^{13}$
from one of the functions $k_{G,b}$ is at most one. Let $\vartheta_w>0$ be an absolute
number such that Lemma~\ref{lem:wl-mixed} applies with $k=12$, $c_{\ast}=c_\lambda$, this
$C_1$ and $\rho=\rho_2$ for all $\vartheta\le2C_\chi\vartheta_w$.

\begin{proposition}[hyperbolicity and windows]\label{prop:wl-windows}
There is an absolute number $\epsilon_c\in(0,\epsilon_1]$, with
$\sqrt{\epsilon_c}\le b_-/(256\pi)$, and for all data satisfying \ref{B1} with
$\tau_w\le\tau_{\mathrm a}$ and \ref{B2} there is a node constant $r_0\in(0,r_0^\sharp]$, such that the
following holds for $0<r\le r_0$ and $0<\epsilon\le\epsilon_c$.
\begin{enumerate}[label=\textup{(\alph*)},leftmargin=*]
\item The objects of Sections~\ref{ss:wl-chart}--\ref{ss:wl-step} are defined in the level of
$P_r$: the remainders $E$ of \eqref{eq:wl-diag} have $C^{13}$-norms at most $\vartheta_w$,
the distance in $C^{13}$ between $k_c$ and $k_{G,b}$ is at most one,
the inner graph\/ $\mathcal G_P$ and the normal lines of Proposition~\ref{prop:wl-graph}
exist, and the conjugated step $\widetilde{\mathcal P}=\Phi^{-1}\circ\mathcal P_{\mathcal
G}\circ\Phi$ of Proposition~\ref{prop:wl-step} is exact and satisfies $h\le h_*$ and
$\|h^{-1}(\widetilde{\mathcal P}-\id)-X_{\mathcal K_{G,b}}\|_{C^6}\le\frac12\vartheta_*$.
\item The map $\widetilde{\mathcal P}$ has a hyperbolic fixed point near $O_{G,b}$; the
corresponding point of\/ $\mathcal G_P$ is the point of the cycle $P_r$ on $\Sigma_+$. The
cycle $P_r$ is hyperbolic in its level: the return map of\/ $\Sigma_+\cap\{g\}$ has $2l-2$
multipliers off the unit circle on $T\mathcal G_P$, which lie in the disc
$|\mu-1|\le\frac12$, and the real multipliers of the lines $N^s$ and $N^u$, of moduli less
than one and greater than one.
\item There is a window of Proposition~\textup{\ref{prop:window}} for
$\widetilde{\mathcal P}$, near a point of $\Gamma_{G,b}$, with the function\/ $\mathsf g$ of
that proposition. The function\/ $\mathsf g$ has a zero in the window, and if there is no point
of the window with $\mathsf g=\mathsf g'=\mathsf g''=0$, then it has a simple zero.
\item A zero of\/ $\mathsf g$ corresponds to a point of a homoclinic orbit of $P_r$. At a
simple zero the stable and the unstable manifolds of $P_r$ are transverse in the level. At a
zero with $\mathsf g'=0$ the traces of these manifolds on $\Sigma_+\cap\{g\}$ have tangent
spaces with exactly one common line.
\end{enumerate}
\end{proposition}

\begin{proof}
We first prove the assertions for every admissible triple with $\varrho_r\le\varrho_c$ and
$\epsilon\le\epsilon_c$, for suitable absolute $\varrho_c,\epsilon_c$; then $r_0$ is the
minimum of $r_0^\sharp$ and $\lambda_s\varrho_c$. Suppose that no such $\varrho_c,\epsilon_c$
exist. Then there is a sequence of admissible triples with $\varrho_{r_\nu}\to0$ and
$\epsilon_\nu\to0$ for each of which one of the assertions fails, and we may assume that the
normalized data converge in $\mathfrak K$. We show that the assertions hold eventually along
this sequence, which is a contradiction.

(a) This holds eventually by Lemmas~\ref{lem:wl-chart}(b) and~\ref{lem:wl-inversion} and
Propositions~\ref{prop:wl-graph} and~\ref{prop:wl-step}; recall that $K_0-3\ge13$.

(b) By (a) and Proposition~\ref{prop:window}, $\widetilde{\mathcal P}$ has a hyperbolic fixed
point near $O_{G,b}$. The corresponding point $\mathfrak p$ of\/ $\mathcal G_P$ is a fixed point of
$\mathcal R_+$, since the graph is invariant; in the lift the increments $\varphi$ and
$\theta^+-\theta$ are small, so they are zero. Hence $\mathfrak p$ lies on a periodic orbit which
consists of one link. The mixed data of this link converge to those of the centre: $q$ is near
$q_*(\theta)$, $\theta$ near $\theta^\circ$, $j=j_0+O(h)$ and
$u=u_0(j)+h^2F_0+h^2R_0\hat u/m$; hence by Lemma~\ref{lem:wl-link} the data $(y_0,p_0,L)$ of
its inner passage satisfy $|y_0-y^\circ-b|\le\rho_c$, $|p_0-p^\circ|\le\frac12\rho_c$ and
$L\to1$, because $(q_*(\theta^\circ),\theta^\circ+\omega q_*(\theta^\circ))=y^\circ$ by
Lemma~\ref{lem:wl-W}(b); since $L\to1$, eventually also $|p_0-p^\circ/L|\le\rho_c$, so the data
lie in the set of uniqueness of Proposition~\ref{prop:wl-cycles}(a). The closing equations
$\mathsf F_1=\mathsf F_2=0$ hold for these data.
By Proposition~\ref{prop:wl-cycles}(a) the solution of these equations in this set is unique
for each $L$, and its level $g_{\mathrm{cyc}}(L)$ is strictly monotone in $L$, since
$|\partial_Lg_{\mathrm{cyc}}|\ge|g_0|$ for small $\epsilon$ and $r$. The level of $\mathfrak p$ is
$g=g_{\mathrm{cyc}}(1)$; hence $L=1$, and $\mathfrak p$ is the point of $P_r$. The derivative of
$\mathcal R_+$ at $\mathfrak p$ preserves $T\mathcal G_P$, on which it is conjugate to the derivative
of $\widetilde{\mathcal P}$ at its hyperbolic fixed point, whose eigenvalues lie in the disc
$|\mu-1|\le\frac12$ by the choice of $h_*$, and the lines $N^s$, $N^u$, which are invariant by
Proposition~\ref{prop:wl-graph}(d); the multipliers of these real lines are real. Since these
three spaces span the tangent space of the level section, the multipliers are as stated, and
none of them lies on the unit circle.

(c) This is Proposition~\ref{prop:window}(d), applicable by (a).

(d) By Proposition~\ref{prop:window}(e) a zero of\/ $\mathsf g$ is a homoclinic point of the
fixed point of $\widetilde{\mathcal P}$, and the corresponding point of\/ $\mathcal G_P$ has a
forward and a backward orbit of $\mathcal R_+$ on $\mathcal G_P$, in the region
$|\mathsf p|\le\mathsf p_1$, which converge to the point of $P_r$; by Lemma~\ref{lem:powers}
these orbits stay near $\Gamma_{G,b}\cup\{O_{G,b}\}$. So the point lies on a homoclinic orbit
of $P_r$. More precisely, the inner unstable arc of the window consists of points whose
backward orbits under $\mathcal R_+$ converge to $P_r$ along $\mathcal G_P$; hence it lies in
the trace $W^u$ of the unstable manifold of $P_r$ on $\Sigma_+\cap\{g\}$, and similarly the
inner stable arc lies in the trace $W^s$ of the stable manifold. The inner arcs are
$(l-1)$-dimensional and $W^s$, $W^u$ are $l$-dimensional.

At a homoclinic point $\mathfrak p_0$ found in the window the line $N^s(\mathfrak p_0)$ is tangent to
$W^s$. Indeed, let $\mathfrak p_i=\mathcal R_+^i\mathfrak p_0$; for large $i$ the point $\mathfrak p_i$ lies on
the local stable manifold of the hyperbolic fixed point, and near the fixed point there is a
continuous family of subspaces $F$ complementary to the tangent spaces of the local stable
manifold and a norm in which $D\mathcal R_+$ expands the components in $F$ modulo the tangent
spaces of the local stable manifold. A vector $\zeta\in N^s(\mathfrak p_0)$ has decaying images
$D\mathcal R_+^i\zeta$, so its component in $F$ modulo $TW^s$ vanishes at large $i$; hence
$D\mathcal R_+^i\zeta\in TW^s$ and $\zeta\in TW^s$. In the same way $N^u(\mathfrak p_0)\subset TW^u$.
Thus
\[
 T_{\mathfrak p_0}W^s=T_{\mathfrak p_0}W^s_{\mathrm{in}}\oplus N^s(\mathfrak p_0),\qquad
 T_{\mathfrak p_0}W^u=T_{\mathfrak p_0}W^u_{\mathrm{in}}\oplus N^u(\mathfrak p_0),
\]
where the inner manifolds are the stable and unstable manifolds of the fixed point of the
step, and $N^s\oplus N^u\oplus T\mathcal G_P$ is the whole tangent space of the level section.
At a simple zero of\/ $\mathsf g$ the inner manifolds are transverse in $T\mathcal G_P$, so by
Lemma~\ref{lem:complementary} $W^s$ and $W^u$ are transverse in the level section, and, adding the direction of the flow, the stable and unstable manifolds of $P_r$ are
transverse in the level. At a zero with $\mathsf g'=0$ the inner tangent spaces have exactly
one common line by Proposition~\ref{prop:window}(e), and by Lemma~\ref{lem:complementary}
the full tangent spaces have the same intersection.
\end{proof}

\begin{proposition}[facts for the correction]\label{prop:wl-facts}
Let $r_0$ and $\epsilon_c$ be as in Proposition~\textup{\ref{prop:wl-windows}}, $0<r\le r_0$
and $0<\epsilon\le\epsilon_c$.
\begin{enumerate}[label=\textup{(\alph*)},leftmargin=*]
\item \emph{Inner multiple zeros.} Let $\mathfrak p_0$ be a point of the window with
$\mathsf g=\mathsf g'=\mathsf g''=0$. Then the hypotheses of Lemma~\textup{\ref{lem:inner-full}}
hold at $\mathfrak p_0$ for the traces $W^u$, $W^s$ of the invariant manifolds of $P_r$ on the level
section $\Sigma_+\cap\{g\}$: there are $C^3$ curves $c_u$ in $W^u$ and $c_s$ in $W^s$ with
$c_u(0)=c_s(0)=\mathfrak p_0$, $c_u'(0)\ne0$, $|c_u(t)-c_s(t)|=O(t^3)$, and the tangent spaces of
$W^u$ and $W^s$ at $\mathfrak p_0$ intersect exactly in the line of $c_u'(0)$. Consequently, in a
canonical window at $\mathfrak p_0$ whose first axis is this line, which exists by
Lemma~\textup{\ref{lem:canonical}} and in which the two traces are graphs over the base, the
condition \eqref{eq:M} holds at $\mathfrak p_0$.
\item \emph{The outer strip.} Let $\mathsf a'=\frac14$ and
$\mathsf X_{\mathrm o}=\{X\in[\frac12-\mathsf a',\frac12+\mathsf a']+\Z\}$. Every orbit which consists of
links passes through $\mathsf X_{\mathrm o}$ exactly once on every outer passage, and the inner passages
do not meet $\mathsf X_{\mathrm o}$. On $\mathsf X_{\mathrm o}$ along such orbits $\dot X=v\ge c_{\mathrm o}>0$ and the
kinetic energy $\frac A2(I+b\cdot J)^2+\frac12J\cdot DJ$ is at least $c_{\mathrm o}$, where
$c_{\mathrm o}$ is a node constant. In particular every homoclinic orbit of $P_r$ through a
point of the window passes through $\mathsf X_{\mathrm o}$ at infinitely many negative times.
\item \emph{Persistence at a fixed strength.} Let $\eta>0$ be fixed, so that
$\epsilon=d\eta/r^2$. Consider the families of corrections\/ $\mathsf H+U_\theta$,
$U_\theta=\sum_{j\le m}\theta_jU_j$, where\/ $\mathsf H$ is the Hamiltonian
\eqref{eq:wall-H} with\/ $\Psi=0$, the functions $U_j$ on $\T^{l+1}$ have norms at most one in
$C^{32}$, and $|\theta|=\|U_\theta\|_{C^{32}}$, as in Section~\ref{ss:wc-setting}; the real
trigonometric polynomials with the spectrum in a given finite set form such a family, with a
suitably normalized basis. For every $r$ as above there are a neighbourhood $\mathcal N_r$ of
$\mathcal E_P(r)$ and a number $\delta_r>0$, which do not depend on the family, such that for
$\mathcal E\in\mathcal N_r$ and\/ $|\theta|\le\delta_r$: the cycle $P_r$ continues to a
hyperbolic cycle $P(\mathcal E,\theta)$ of the level $\mathcal E$ of\/ $\mathsf H+U_\theta$;
the inner graph, the normal lines, the conjugated exact step and a window of
Proposition~\ref{prop:window} near the same point of $\Gamma_{G,b}$ exist, and the function
$\mathsf g$ of the window is of class $C^3$ in the point, $\mathcal E$ and $\theta$, each of
its partial derivatives of order at most three being bounded independently of the family; the
assertions (c), (d) of Proposition~\ref{prop:wl-windows} and (a), (b) above hold. The cycles
$P(\mathcal E,0)$ are the cycles $P_{r'}$ of the levels $\mathcal E$.
\end{enumerate}
\end{proposition}

\begin{proof}
(a) Let $(q_w,y_w;p_{q,w},p_{y,w})$ be the canonical coordinates of the window, in which the
inner arcs are graphs of $\mathsf u$ and $\mathsf v$ with $\mathsf u-\mathsf v=\partial\mathsf
B$, and let $Y(q_w)$ and\/ $\mathsf g(q_w)=\partial_{q_w}\mathsf B(q_w,Y(q_w))$ be as in
Proposition~\ref{prop:window}; $\mathfrak p_0$ corresponds to $q_w=q_0$. The curves
$t\mapsto(q_0+t,Y(q_0+t);\mathsf u(q_0+t,Y(q_0+t)))$ and the same with $\mathsf v$ lie on the
inner arcs, their difference is $(0,0;\partial\mathsf B(q_0+t,Y(q_0+t)))=(0,0;\mathsf
g(q_0+t),0)=O(t^3)$, and their velocity at $t=0$ is not zero. Composing with $\Phi$ and with the
embedding of the graph, which are of class $C^{10}$, we obtain curves $c_u$, $c_s$ in the
inner manifolds, hence in $W^u$, $W^s$, with the same properties. At a zero with $\mathsf
g'=0$ the tangent spaces of $W^u$ and $W^s$ intersect exactly in one line by
Proposition~\ref{prop:wl-windows}(d), and this line contains $c_u'(0)$, which is tangent to
both inner arcs.

(b) An outer passage goes from $X=\mathsf a$ to $X=1-\mathsf a$ with
$\frac{v^2}{2A}\ge c_{\mathsf a}$, as shown before Section~\ref{ss:wl-cycles}, and
$\mathsf a<\frac14$; an inner passage satisfies $|X|<\mathsf a$ by
Lemma~\ref{lem:wl-bvp}(a). Since $v>0$ on an outer passage, it crosses the strip exactly once.
The kinetic energy differs from $\frac{v^2}{2A}$ by $\frac{r^2}d\mathsf K_G(p)=O(r^2)$, so it is
at least $\frac12c_{\mathsf a}$ for small $r$, and we take $c_{\mathrm o}=\min(\frac12c_{\mathsf
a},\sqrt{2Ac_{\mathsf a}})$. A homoclinic orbit
through a point of the window is an orbit of $\mathcal R_+$, so it consists of links at all
times.

(c) For the fixed $\eta$ and $r$ all the scales $h$, $m$, $\mathsf n$, $R_0$ and the
normalizing objects $j_0$, $\alpha_r$, $u_0$, $q_c$, $k_c$, $F_0$ are fixed positive numbers or
fixed functions; we keep them, together with the cut-off $\chi_1$, the frames $\Pi_\pm$ and the
diffeomorphism $\Phi$, unchanged. The return map $\mathcal R_+$ of the level section of\/
$\mathsf H+U_\theta$ is of class $C^{31}$ in the point, $\mathcal E$ and $\theta$, for
$\mathcal E$ near $\mathcal E_P(r)$ and small\/ $|\theta|$, on the relevant compact part of the
section: the times of the passages are bounded and the ends are transversal to the flow. As
$(\mathcal E,\theta)\to(\mathcal E_P(r),0)$ it converges in $C^{30}$ to the map for
$(\mathcal E_P(r),0)$, uniformly with respect to the family, because it depends on the family
only through the function $U_\theta$; and each of its partial derivatives with respect to
$\theta$ of order at most three involves at most three of the functions $U_j$, so it is bounded
independently of the family. By Lemma~\ref{lem:wl-link}(b) the mixed coordinates are obtained
from $\mathcal R_+$ by a local inversion which depends smoothly on $(\mathcal E,\theta)$. Hence
the relation \eqref{eq:wl-diag} for $(\mathcal E,\theta)$ has the same form, with remainders
which differ from those for $(\mathcal E_P(r),0)$ by an amount which is small in $C^{13}$ for
$(\mathcal E,\theta)$ near $(\mathcal E_P(r),0)$. For such parameters the norms of the
remainders are at most $2\vartheta_w$ by Proposition~\ref{prop:wl-windows}(a), and the function
$\lambda_c$ is unchanged, so Lemma~\ref{lem:wl-mixed} applies by the choice of $\vartheta_w$,
for every fixed $(\mathcal E,\theta)$. For the smoothness in the parameters we fix
$(\mathcal E_0,\theta_0)$ and use the parameters $(\mathcal E',\theta')$ with
$(\mathcal E,\theta)=(\mathcal E_0,\theta_0)+\kappa\,(\mathcal E',\theta')$,
$|(\mathcal E',\theta')|\le1$, where the factor $\kappa>0$ is so small that the derivatives of
the remainders of \eqref{eq:wl-diag} with respect to $(\mathcal E',\theta')$ are at most
$\vartheta_w$. Such a rescaling, as in the proof of Proposition~\ref{prop:saddle-step}(b), is
necessary: in the chart the derivatives with respect to the original parameters contain the
large factor $m/(h^2R_0)$. We include $(\mathcal E',\theta')$ in the central variables with
zero increments, as in Remark~\ref{rem:maps}(2); the constants of Lemma~\ref{lem:wl-mixed} do
not depend on the number of the central variables, and by the uniqueness in
Lemma~\ref{lem:wl-mixed}(a) the graph obtained in this way consists of the graphs for the fixed
values of the parameters. We obtain the graph and the lines, of class $C^{12}$ in all
variables. A partial derivative of order at most three with respect to $\theta$ involves at
most three coordinates $\theta_j$, $j\in\mathsf J$; it does not change if the family is
restricted to the parameters $\theta_0+\sum_{j\in\mathsf J}t_j\mathbf e_j$, where $\mathbf e_j$
are the coordinate vectors of\/ $\R^m$, and for this restricted family the factor $\kappa$ can
be chosen depending only on $\eta$ and $r$. Hence these derivatives are bounded independently
of the family. The
exactness and the reduction of the form are repeated for each $(\mathcal E,\theta)$; the form
$\beta$ depends smoothly on the parameters, and we compose the fixed $\Phi$ with the flow which
reduces the small change of $\beta$. The resulting step satisfies the inequality of
Proposition~\ref{prop:wl-windows}(a) with $\vartheta_*$ in place of $\frac12\vartheta_*$, so
Proposition~\ref{prop:window} applies, with the smooth dependence on the parameters of
Remark~\ref{rem:window}(2), and the same rescaling of the parameters gives the bounds of the
derivatives of $\mathsf g$. The fixed point of the step continues, and the corresponding cycle
is the hyperbolic continuation of $P_r$; for $\theta=0$ it is the cycle of the family $P_{r'}$
with the level $\mathcal E$, by the uniqueness of the continuation and
Proposition~\ref{prop:wl-cycles}(c). The proofs of (a), (b) and of
Proposition~\ref{prop:wl-windows}(d) use only the properties just listed; for (b) the
inequalities for an outer passage and $|X|<\mathsf a$ on an inner passage are strict and
persist. The neighbourhood $\mathcal N_r$ and the number $\delta_r$ are determined by the
smallness of the changes of the remainders and of the step, which depends on the family only
through $|\theta|$.
\end{proof}

\subsection{The centre near the old saddle and the cycle \texorpdfstring{$C_s$}{C}}
\label{ss:wl-centre}
For $r=0$ the system \eqref{eq:wl-system} is the product of the pendulum and of the space of
the variables $(y,p)$, which consists of equilibria. The space $\{X=0,\ v=0\}$ is normally
hyperbolic, and it persists.

\begin{lemma}[the centre and its leaves]\label{lem:wl-centre}
Let $k=3$. There are node constants $\rho_1,r_{\mathcal M},C>0$ such that for
$0\le r\le r_{\mathcal M}$ and $0\le\epsilon\le\epsilon_0$ the following holds.
\begin{enumerate}[label=\textup{(\alph*)},leftmargin=*]
\item There is a function $\mathsf z=\mathsf z(y,p)$ with values in the plane of $(X,v)$,
defined for $|p|\le1$, periodic in $y$ and of class $C^k$, such that its graph $\mathcal M$ is
invariant under \eqref{eq:wl-system} in both directions of time as long as $|p|\le1$,
contains every orbit which stays in the set $\{|X|\le\rho_1,\ |p|\le\frac12\}$ for all times,
and $\|\mathsf z\|_{C^k}\le Cr^2\epsilon$.
\item On $\mathcal M$ the function $g$ is equal to $g_{\mathcal M}(y,p)=\mathsf
K_\epsilon(y,p)+O(r^2\epsilon^2)$ in $C^k$, and in the slow time $t'=rt$ the field of
\eqref{eq:wl-system} restricted to $\mathcal M$ is $(Gp,-\epsilon\nabla Z(y))+O(r^2\epsilon^2)$
in $C^{k-1}$; the function $g_{\mathcal M}$ is constant on its orbits.
\item There are $\rho_1'\in(0,\rho_1]$ and functions $v_s,v_u$ of $(X,y,p)$, defined for
$|X|\le\rho_1'$, $|p|\le\frac12$, periodic in $y$ and of class $C^k$ with norms bounded uniformly
in $r$ and $\epsilon$, such that $\partial_Xv_s\le-0.995\lambda_s$,
$\partial_Xv_u\ge0.995\lambda_s$, and the field of \eqref{eq:wl-system} is tangent to the
hypersurfaces $\{v=v_s\}$ and $\{v=v_u\}$. Every point of $\{v=v_s\}$ lies on the strong stable
fibre of a point $\pi_s(X,y,p)$ of\/ $\mathcal M$; as long as the orbit of this base stays in
$\{|p|\le\frac12\}$, the orbit of the point is asymptotic to it in the future, and the values of
$g$ on the two orbits coincide. The map $\pi_s$ is of class $C^k$, depends continuously on
$(r,\epsilon)$ in $C^1$ up to $r=0$, and for $r=0$ it is $(X,y,p)\mapsto(y,p)$. The same holds
for the second hypersurface, the negative times and the map $\pi_u$.
\end{enumerate}
\end{lemma}

\begin{proof}
This is Lemma~\ref{lem:centre-saddle} with the vectors $y,p$ in place of the scalars and
$\epsilon$ in place of $\delta$, and its proof applies: in the variables
$y_\pm=\frac12(X\pm v/\lambda_s)$ we modify the system outside the set under consideration,
replace $p$ in the equation for $y$ by a bounded function of $p$ which coincides with $p$ for
$|p|\le1$, replace the coefficient $r^2\epsilon$ of the force in the equation for $v$ by an
independent parameter $\mathsf e$, and apply Theorem~\ref{thm:graph},
Remark~\ref{rem:graph-parameters}(2) and Theorem~\ref{thm:fibres}, with $(y,p)$ as the central
variables and $(r,\epsilon,\mathsf e)$, multiplied by a small constant, as parameters. For
$\mathsf e=0$ the space $\{X=v=0\}$ is invariant, which gives the bound for $\mathsf z$. The
regularity of the graph and of the fibres in the parameters, which includes $r=0$, gives the
continuity of $\pi_s$; for $r=0$ the slow variables are constant along the fibres, which are
the branches of the separatrix of the pendulum. The formula for $g_{\mathcal M}$ follows from
$\frac{v^2}{2A}+V(X)=O(r^4\epsilon^2)$ and $Z(y+bX)-Z(y)=O(r^2\epsilon)$ on $\mathcal M$, and the
formula for the field from the substitution of\/ $\mathsf z$ into \eqref{eq:wl-system}. In
(c), unlike Lemma~\ref{lem:centre-saddle}, the variable $p$ is not almost constant along the
orbits on $\mathcal M$, so the statement is made as long as the base stays in the domain.
\end{proof}

We now compute the cycle $C_s$ in the slow limit for the diagonal data. For $\epsilon>0$ and $g$
near $s_1b_1^2/2$ let $u_g(q)$ be the function defined by
\begin{equation}\label{eq:wl-ug}
 \tfrac12\,s_1u_g(q)^2+\epsilon\kappa^2\cos(2\pi q)+\epsilon\sum_{i\ge2}s_i=g,\qquad
 s_1u_g(q)<0 .
\end{equation}

\begin{lemma}[the diagonal slow cycle]\label{lem:wl-slow-C}
Let $G=\diag(s)$, $b=(b_1,0)$ and $0<\epsilon\le\epsilon_c$; then $\omega=0$, and the mixed
coordinates are $(q,\theta,u,j)=(y_1,y_\perp,p_1,p_\perp)$.
\begin{enumerate}[label=\textup{(\alph*)},leftmargin=*]
\item The level $g^{\mathrm d}_P(\epsilon)$ of the slow cycle of
Proposition~\ref{prop:wl-cycles}(a) with $L=1$ is the unique $g$ near $s_1b_1^2/2$ with
$\int_{-b_1/2}^{b_1/2}|u_g(q)|^{-1}dq=1$. The beginning of its link on $\Sigma_+$ is the point
$O$ with $y=(-\frac12b_1,z_*)$, $p=(u_g(-\frac12b_1),0)$.
\item In the level $g=g^{\mathrm d}_P(\epsilon)$ the set
$C_s^0=\{y_\perp=z_*,\ p_\perp=0,\ p_1=u_g(y_1)\}$ is a cycle of the slow flow, along which $y_1$
decreases. Its period is $T_c(g)=\int_0^1|u_g|^{-1}dq$, with
$\partial_gT_c=-s_1\int_0^1|u_g|^{-3}dq$, and the return map of the section $\{y_1=0\}$ in the
level has the multipliers $\exp(\pm2\pi\sqrt\epsilon\,T_c)$, each of multiplicity $l-1$.
\item $\bigl||u_g|^2-b_1^2\bigr|\le4\epsilon\kappa^2$ and $|u_g'|\le4\pi\epsilon\kappa^2/b_-$;
consequently
\[
 \frac{|u_g+s_1b_1|}{\sqrt\epsilon}\le\frac1{64},\qquad\frac{|u_g'|}{\sqrt\epsilon}\le\frac1{64}.
\]
\item The slopes of the curve $p_1=u_g(y_1)$ at the points $y_1=\pm\frac12b_1$ are opposite,
and
\[
 \bigl|u_g'(\tfrac12b_1)-u_g'(-\tfrac12b_1)\bigr|=\frac{4\pi\epsilon\kappa^2\sin(\pi b_1)}
 {|u_g(\frac12b_1)|}>0 .
\]
\end{enumerate}
\end{lemma}

\begin{proof}
For the diagonal data the slow Hamiltonian is the sum of the Hamiltonians
$\frac12s_1p_1^2+\epsilon\kappa^2\cos(2\pi y_1)$ and
$\frac12s_ip_i^2+\epsilon\cos(2\pi y_i)$, $i\ge2$. The set $\{y_\perp=z_*,\ p_\perp=0\}$ consists
of equilibria of the transverse pairs, each of which is a saddle: linearizing
$\ddot y_i=s_i\dot p_i=2\pi\epsilon s_i\sin(2\pi y_i)$ at $z_{*i}$ we get
$\ddot y_i=4\pi^2\epsilon\,(y_i-z_{*i})$, with the exponents $\pm2\pi\sqrt\epsilon$,
independently of the sign $s_i$.

(a) Consider the slow link which begins at $O$: it is shifted to $(\frac12b_1,z_*)$ with the
same momentum, which lies on the level since $u_g$ is even, and it returns to $q=-\frac12b_1$
along the curve $p_1=u_g(q)$ in the time $\int_{-b_1/2}^{b_1/2}|u_g|^{-1}dq$, with the
momentum $u_g(-\frac12b_1)$, while the transverse pairs stay at the saddles. Thus if the
integral is one, this is a solution of the slow closing equations with $L=1$; its inner data
$y_0=(\frac12b_1,z_*)=y^\circ+b$ and $p_0=(u_g(\frac12b_1),0)$ lie in the set of uniqueness of
Proposition~\ref{prop:wl-cycles}(a), because by (c) below
$|p_0-p^\circ|=\bigl||u_g(\frac12b_1)|-b_1\bigr|\le4\epsilon\kappa^2/b_1\le\rho_c$, where
$p^\circ=(-s_1b_1,0)$, since $\kappa\le1$ and $\epsilon\le\epsilon_1\le\frac14b_-\rho_c$.
For $\epsilon=0$ the integral is $b_1/\sqrt{2s_1g}$, which equals one for $g=s_1b_1^2/2$ and has
the derivative $-s_1/b_1^2$ in $g$ there; so for small $\epsilon$ there is a unique level near
$s_1b_1^2/2$ with the integral one.

(b) On $C_s^0$ we have $\dot y_1=s_1u_g<0$. The derivative of $T_c$ follows from
$\partial_g|u_g|=s_1/|u_g|$. In the level, the section $\{y_1=0\}$ has the coordinates
$(y_\perp,p_\perp)$, the momentum $p_1$ being determined by the level since $s_1p_1\ne0$. The
transverse pairs evolve independently; the return time depends on the energy of the first pair,
which differs from its value on $C_s^0$ by the sum of the transverse energies, and the latter is
of the second order at the saddles. Hence the linearized return map is the product of the
linearized flows of the transverse saddles during the time $T_c$.

(c) By the mean value theorem there is a point of $[-\frac12b_1,\frac12b_1]$ with $|u_g|=b_1$;
comparing \eqref{eq:wl-ug} at this point and at any other point we get the first bound. Hence
$|u_g|\ge\frac12b_1$, since $4\epsilon\le\frac34b_-^2$, and differentiating \eqref{eq:wl-ug},
$u_g'=2\pi\epsilon\kappa^2\sin(2\pi q)/(s_1u_g)$, which gives the second bound. Further
$|u_g+s_1b_1|=\bigl||u_g|-b_1\bigr|\le4\epsilon\kappa^2/b_1$, and since
$\sqrt\epsilon\le\sqrt{\epsilon_c}\le b_-/(256\pi)$, both quotients are at most
$4\sqrt{\epsilon_c}\,\pi/b_-\le\frac1{64}$.

(d) This follows from the formula for $u_g'$ and the evenness of $u_g$.
\end{proof}

\begin{proposition}[the cycle $C_s$]\label{prop:wl-C}
Let $\epsilon_\star\in(0,\epsilon_c]$ be fixed. There is an absolute number
$\tau_C(\epsilon_\star)\in(0,\tau_{\mathrm a}]$, and for all data satisfying \ref{B1} with
$\tau_w\le\tau_C(\epsilon_\star)$ and \ref{B2} a node constant
$r_4\in(0,\min\{r_0,r_{\mathcal M}\}]$, where $r_{\mathcal M}$ is the number of
Lemma~\textup{\ref{lem:wl-centre}}, such that for $0<r\le r_4$ and $\epsilon=\epsilon_\star$
the following holds, where $g$ is the level of $P_r$.
\begin{enumerate}[label=\textup{(\alph*)},leftmargin=*]
\item In the level $g$ there is a cycle $C_s\subset\mathcal M$ which is a graph over the angle
$y_1$; along it $y_1$ decreases by one in a period, $|X|+|v|\le Cr^2\epsilon$, and it is
simple, with the winding $(0,-\mathbf e_1)$.
\item $C_s$ is hyperbolic in its level: the return map of a transversal section in the level
has $2l-2$ multipliers of the directions tangent to $\mathcal M$, which lie in the disc
$|\mu-1|<\frac12$, and two positive multipliers of the directions of the strong stable and
unstable fibres, less than one and greater than one; in particular no multiplier is a negative
real number. It belongs to an analytic family of cycles of the same kind and with the same
properties, parametrized by the level $\mathcal E=\frac{r^2}dg'$, $|g'-g|\le\frac12\tau_C$,
whose period $\mathcal T$ satisfies $d\mathcal T/d\mathcal
E=\frac d{r^3}\bigl(-s_1\int_0^1|u_g|^{-3}dq+\mathsf e_C\bigr)\ne0$ at the fixed $r$, where
$u_g$ is the function \eqref{eq:wl-ug} for the diagonal data and the level
$g^{\mathrm d}_P(\epsilon_\star)$, and\/ $|\mathsf e_C|$ is at most half of the integral.
\item Near $\mathcal M$ the stable manifold of $C_s$ in the level is the set of the points with
$v=v_s(X,y,p)$ and $\pi_s(X,y,p)\in W^s_{\mathcal M}(C_s)$, where $W^s_{\mathcal M}(C_s)$ is the
stable manifold of $C_s$ for the flow on $\mathcal M$ in the level; similarly for the unstable
manifold.
\item As functions of $y_1$ on $C_s$, together with their first derivatives,
\[
 \Bigl|\frac{p_1}{\sqrt\epsilon}+\frac{s_1b_1}{\sqrt\epsilon}\Bigr|\le\frac1{64}+\frac1{128},
 \qquad\frac{|p_\perp|}{\sqrt\epsilon}+|y_\perp-z_*|\le\frac1{128}.
\]
\end{enumerate}
\end{proposition}

\begin{proof}
\emph{The slow systems.} For $(G,b)\in\mathfrak K$ consider the slow Hamiltonian $\mathsf
K_{\epsilon_\star}$. For the diagonal data and the level $g^{\mathrm d}_P(\epsilon_\star)$ it has
the hyperbolic cycle $C_s^0$ of Lemma~\ref{lem:wl-slow-C}. A cycle which is hyperbolic in its
level continues, as a hyperbolic cycle, to the nearby levels and to the nearby Hamiltonians,
depending smoothly on them; the period derivative $\partial_gT_c\ne0$ persists, and the
continued cycle is close to $C_s^0$ in $C^1$ as a graph over $y_1$. The slow level
$g^\flat_P(G,b)$ of Proposition~\ref{prop:wl-cycles}(a) with $L=1$ depends continuously on
$(G,b)$. Hence there is $\tau_C$, depending only on $\epsilon_\star$, $l$, $s$, $b_\pm$,
$\kappa$, such that for $\|G-\diag(s)\|+|b_\perp|\le\tau_C$ and $|g-g^\flat_P(G,b)|\le\tau_C$ the
slow system has the continued cycle $C_s^\flat$ in the level $g$, with the following three
properties. The sum of the norms in $C^1$ of the differences between the functions
$p_1/\sqrt{\epsilon_\star}$, $p_\perp/\sqrt{\epsilon_\star}$ and $y_\perp$ of $y_1$ on
$C_s^\flat$ and on $C_s^0$ is at most $\frac1{256}$; the derivative of the period of
$C_s^\flat$ with respect to the level differs from $\partial_gT_c$ by at most a quarter of
its absolute value; and the multipliers of the return map of the section $\{y_1=0\}$ in the
level at the point of $C_s^\flat$ lie in the disc $|\mu-1|<\frac14$. For the last property
note that for the diagonal data these multipliers are $\exp(\pm2\pi\sqrt{\epsilon_\star}\,T_c)$
by Lemma~\ref{lem:wl-slow-C}(b), where $2\pi\sqrt{\epsilon_\star}\,T_c\le\frac1{64}$, because
$T_c\le2/b_1$ by the bound $|u_g|\ge\frac12b_1$ of the proof of Lemma~\ref{lem:wl-slow-C}(c)
and $\sqrt{\epsilon_\star}\le b_-/(256\pi)$; so they lie in the disc $|\mu-1|<\frac1{50}$, and
the multipliers of the continued cycle depend continuously on $(G,b)$ and $g$. Here the
compactness of the range $[b_-,b_+]$ of $b_1$ is used.

\emph{The flow on $\mathcal M$.} By Lemma~\ref{lem:wl-centre}(b) the flow on $\mathcal M$ in
the slow time, with its first integral $g_{\mathcal M}$, differs from the slow flow with
$\mathsf K_{\epsilon_\star}$ by $O(r^2)$ in $C^{k-1}$, and by
Proposition~\ref{prop:wl-cycles}(a) the level of $P_r$ differs from $g^\flat_P(G,b)$ by $O(r)$.
The return map of the section $\{y_1=0\}$ of the level $\{g_{\mathcal M}=g\}$ in $\mathcal M$
is therefore $C^1$-close to that of the slow system, and for small $r$ it has a hyperbolic fixed
point near the point of $C_s^\flat$, whose multipliers lie in the disc $|\mu-1|<\frac12$ by the
continuity of the eigenvalues. This holds uniformly for the levels $g'$ with
$|g'-g|\le\frac12\tau_C$, which satisfy $|g'-g^\flat_P(G,b)|\le\tau_C$ for small $r$. For the
level $g$ the corresponding orbit $C_s$ lies in $\mathcal M$, hence is an
orbit of \eqref{eq:wl-system}, and it is at the distance at most $\frac1{256}$ from $C_s^\flat$
in $C^1$, in the same sense, and the derivative of its period in the slow time with respect
to the level is close to that of $C_s^\flat$. This gives (a), the bound for $X,v$ being that
for\/ $\mathsf z$;
since $X$ is bounded on $C_s$ and $y_1$ decreases by one, $z_1=y_1+b_1X$ decreases by one and
$z_\perp$ returns, which is the winding $(0,-\mathbf e_1)$.

(b), (c) The hyperbolicity in the level and (c) follow from Lemma~\ref{lem:wl-centre}(c)
exactly as in the proof of Lemma~\ref{lem:cycle-C}: the union of the strong stable fibres of
the points of $C_s$ is a surface in the level, invariant under the flow, whose trace on a
transversal section $\Sigma'$ in the level is an invariant curve on which the return map
contracts at least like $2e^{-\lambda_s\mathcal T/2}$, where the period $\mathcal T$ is of order
$1/r$, and similarly for the unstable fibres; together with the $2l-2$ directions tangent to
$\mathcal M$, on which the return map is hyperbolic with the multipliers found above, they span
the tangent space of the section.

The multipliers of the two invariant curves are positive. For a point $\mathfrak q$ of the
hypersurface $\{v=v_s\}$ let $\xi(\mathfrak q)$ be the difference of the coordinates $X$ of
$\mathfrak q$ and of $\pi_s(\mathfrak q)$. Since $\pi_s$ is $C^1$-close to the projection
$(X,y,p)\mapsto(y,p)$ for small $r$ \textup{(}Lemma~\ref{lem:wl-centre}(c)\textup{)}, every
strong stable fibre is a graph over the interval $|X|\le\rho_1'$, and on the fibre of a point
$\mathfrak b$ of\/ $\mathcal M$ the function $\xi$ is $X-X(\mathfrak b)$; so $\xi$ vanishes
exactly on $\mathcal M$. The hypersurface and $\mathcal M$ are invariant, so along the orbit of
a point $\mathfrak q\notin\mathcal M$ close to $C_s$ the function $\xi$ does not vanish during
a bounded time, and it keeps its sign. On the invariant curve of\/ $\Sigma'$ the function $\xi$
is a $C^1$ coordinate: its differential at the point $\mathfrak c_0$ of $C_s$ vanishes on the
direction of the flow, which is tangent to $\mathcal M$, and is equal to one on the tangent
vector of the fibre of $\mathfrak c_0$ with $dX=1$. Hence in this coordinate the return map of
the curve preserves the sign of $\xi$, and its derivative at $\mathfrak c_0$, which is the
multiplier of the curve, is positive, being different from zero. The unstable curve is treated
in the same way, with the unstable fibres and the inverse map. Thus no multiplier of $C_s$ is a
negative real number.

The continuation in the level is analytic, and the continued cycles lie on $\mathcal M$ by
part~(a) of Lemma~\ref{lem:wl-centre}; for the levels $g'$ with $|g'-g|\le\frac12\tau_C$ they
are the cycles found above, and the same arguments give them the same properties. At the
fixed $r$ the period is $\mathcal T=T^{(r)}_c(g)/r$, where the slow period $T^{(r)}_c$ is
$C^1$-close to $T_c$, and $\mathcal E=\frac{r^2}dg$; this gives the derivative.

(d) By Lemma~\ref{lem:wl-slow-C}(c), on $C_s^0$ the first quotient and its derivative are at most
$\frac1{64}$, and on $C_s^0$ we have $p_\perp=0$, $y_\perp=z_*$. The distances from $C_s^0$ to
$C_s^\flat$ and from $C_s^\flat$ to $C_s$ add at most $\frac1{128}$.
\end{proof}

\subsection{The connections between \texorpdfstring{$P$}{P} and \texorpdfstring{$C_s$}{C}}
\label{ss:wl-connections}
In this subsection $\epsilon=\epsilon_\star\in(0,\epsilon_c]$ is fixed; recall that the number
$\mathsf a$ of the sections satisfies $\mathsf a\le\rho_1'$, so that the fibres of
Lemma~\ref{lem:wl-centre}(c) reach the sections. On the level section $\Sigma_+\cap\{g\}$ we use the coordinates $(y,p)$, with
$y_1$ in a lift near $-\frac12b_1$. For the diagonal data and $r=0$ let $O$ be the point of
Lemma~\ref{lem:wl-slow-C}(a), let $\mathfrak l_\pm$ be the lines spanned by the vectors with
$\delta y_1=1$, $\delta p_1=u_g'(\pm\frac12b_1)$ and the other components zero, and let
$E^s,E^u$ be the stable and the unstable subspaces of the linearized transverse saddles, in
the space of $(\delta y_\perp,\delta p_\perp)$. By Lemma~\ref{lem:wl-slow-C}(d) the lines
$\mathfrak l_+$ and $\mathfrak l_-$ are different \textup{(}Figure~\ref{fig:slow-cycle}\textup{)}, so
\[
 E_S=\mathfrak l_+\oplus E^s,\qquad E_U=\mathfrak l_-\oplus E^u
\]
are complementary $l$-dimensional subspaces of $\R^{2l}$. We write a vector as $\zeta_S+\zeta_U$,
$\zeta_S\in E_S$, $\zeta_U\in E_U$, and use the maximum norm of the coordinates with respect to
the basis consisting of the vectors spanning $\mathfrak l_\pm$ and of eigenvectors of the transverse
saddles.

\input{figures/fig-slow-cycle}

\begin{lemma}[links with a free duration]\label{lem:wl-free-link}
There are absolute numbers $\tau_{\mathrm c}(\epsilon_\star)\in(0,\tau_C(\epsilon_\star)]$ and
$\rho_3(\epsilon_\star)>0$, and for data with $\tau_w\le\tau_{\mathrm c}$ a node constant $r_5\in(0,r_4]$,
such that for $0<r\le r_5$, and also for the slow systems $r=0$, the following holds; let
$\mathfrak p_P$ be the point of the cycle $P_r$ \textup{(}of the slow cycle for $r=0$\textup{)} on
$\Sigma_+$, and $\nu_\star=\frac12(1+e^{-2\pi\sqrt{\epsilon_\star}})$.
\begin{enumerate}[label=\textup{(\alph*)},leftmargin=*]
\item Near $(\mathfrak p_P,\mathfrak p_P)$ the graph of the return map $\mathcal R_+$ of the level
section \textup{(}for $r=0$: the relation between the beginning and the end of the slow links
of the level $g$\textup{)} is the set of the pairs $(\mathfrak p_P+\zeta_S+\zeta_U,\
\mathfrak p_P+\zeta^+_S+\zeta^+_U)$ with $|\zeta_S|,|\zeta^+_U|\le\rho_3$ and
\[
 (\zeta^+_S,\zeta_U)=\mathfrak F(\zeta_S,\zeta^+_U),\qquad\mathfrak F(0)=0,\qquad
 \mathrm{Lip}\,\mathfrak F\le\nu_\star ,
\]
in the maximum norm; $\mathfrak F$ depends continuously in $C^1$ on $(G,b)$ and on
$r\in[0,r_5]$.
\item For $|\zeta_{S,0}|\le\frac12\rho_3$ there is exactly one sequence
$(\zeta_{S,i},\zeta_{U,i})_{i\ge0}$ with $|\zeta_{S,i}|,|\zeta_{U,i}|\le\rho_3$ and
$(\zeta_{S,i+1},\zeta_{U,i})=\mathfrak F(\zeta_{S,i},\zeta_{U,i+1})$; it tends to zero exponentially, and
$\zeta_{U,0}=\mathfrak t^s(\zeta_{S,0})$ with a $C^1$ function $\mathfrak t^s$, $\mathfrak t^s(0)=0$.
For $r>0$ the points $\mathfrak p_P+\zeta_{S,0}+\mathfrak t^s(\zeta_{S,0})$ form an $l$-dimensional disc
in the trace of the stable manifold of $P_r$ on $\Sigma_+\cap\{g\}$. The same holds for the
unstable manifold, with a function $\zeta_{S,0}=\mathfrak t^u(\zeta_{U,0})$. As $(G,b)$ tends to the
diagonal data and $r\to0$, the functions $\mathfrak t^s$ and $\mathfrak t^u$ converge in $C^1$
to those of the diagonal slow limit, whose derivatives at the origin vanish; thus the
tangent spaces of the two discs at $\mathfrak p_P$ tend to $E_S$ and $E_U$.
\end{enumerate}
\end{lemma}

\begin{proof}
\emph{Parametrization by the duration.} For $(y,p_\perp,L)$ near the data of $\mathfrak p_P$ and
$L=1$ consider the point of\/ $\Sigma_+$ with the coordinates $(y,p)$, where $p_1$ is chosen so
that the inner passage of the duration $L/r$ which begins at $\mathcal O_g(y,p)+(b,0)$ has the
level $g$. By Lemma~\ref{lem:wl-bvp}(d) this level is $\mathsf K_\epsilon(y+b,p)+O(r)$, and
$\partial_{p_1}\mathsf K_\epsilon=(Gp)_1$ is close to $-b_1$; so $p_1$ is determined by the
implicit function theorem. The link which begins at this point and has this inner passage
ends at a point of\/ $\Sigma_+$; we obtain a map $\mathfrak L_r:(y,p_\perp,L)\mapsto$ (beginning,
end), whose image is the graph of $\mathcal R_+$ near $(\mathfrak p_P,\mathfrak p_P)$, since a link is
determined by its beginning. By Lemma~\ref{lem:wl-bvp}(d), as $r\to0$ the maps $\mathfrak L_r$
converge in $C^1$ to the map $\Lambda_0$ which sends $(y,p_\perp,L)$ to the pair
$\bigl((y,p),\varphi^L_\epsilon(y+b,p)\bigr)$ with $\mathsf K_\epsilon(y+b,p)=g$.

\emph{The diagonal limit.} Let the data be diagonal and $r=0$, at the point which corresponds
to $(O,O)$ and $L=1$. A variation $(\delta y_1,\delta y_\perp,\delta p_\perp,\delta L)$
changes the beginning by $\delta y_1\,\mathfrak l^0_++\delta t$, where $\mathfrak l^0_+$ is the vector
spanning $\mathfrak l_+$ and $\delta t=(\delta y_\perp,\delta p_\perp)$: the variation of $p_1$ is
determined by the level at the shifted point $(\frac12b_1,z_*)$, where the transverse
energies have zero differential. The end is changed by
\[
 \bigl(\delta y_1-|u_g(-\tfrac12b_1)|\,\delta L\bigr)\,\mathfrak l^0_-+e^{\mathsf A}\delta t,
\]
where $\mathfrak l^0_-$ spans $\mathfrak l_-$ and $e^{\mathsf A}$ is the linearized flow of the transverse
saddles during the slow time one: the first pair moves along its level curve, the velocity of
$y_1$ at the end is $-|u_g(-\frac12b_1)|$, the transport along the curve from $\frac12b_1$ to
$-\frac12b_1$ preserves $\delta y_1$ because $u_g$ is even, and the variation of $L$ does not
affect the transverse pairs, whose velocities vanish at the saddles. Decomposing into the
components in $E_S$ and $E_U$, with $e^{\mathsf A}$ preserving $E^s$ and $E^u$, we get
\[
 \zeta_S=\delta y_1\,\mathfrak l^0_++(\delta t)^s,\quad\zeta_U=(\delta t)^u,\quad
 \zeta^+_S=e^{\mathsf A}(\delta t)^s,\quad\zeta^+_U=\bigl(\delta y_1-|u_g|\,\delta
 L\bigr)\mathfrak l^0_-+e^{\mathsf A}(\delta t)^u .
\]
The map $(\delta y_1,\delta L,\delta t)\mapsto(\zeta_S,\zeta^+_U)$ is invertible, because
$|u_g|\ne0$, and in terms of $(\zeta_S,\zeta^+_U)$
\[
 \zeta^+_S=e^{\mathsf A}\bigl[\zeta_S\bigr]^s,\qquad\zeta_U=e^{-\mathsf A}\bigl[\zeta^+_U\bigr]^u,
\]
where $[\cdot]^s$ and $[\cdot]^u$ are the components in $E^s$ and $E^u$. The longitudinal
components do not enter, and $e^{\mathsf A}$ on $E^s$ and $e^{-\mathsf A}$ on $E^u$ multiply the
eigenvectors by $e^{-2\pi\sqrt{\epsilon_\star}}$. Thus, in the diagonal limit, the graph is
locally of the form $(\zeta^+_S,\zeta_U)=\mathfrak F_0(\zeta_S,\zeta^+_U)$ with
$\|D\mathfrak F_0(0)\|=e^{-2\pi\sqrt{\epsilon_\star}}$ in the maximum norm. This holds although
the projection of the graph to the beginning alone is degenerate in the limit.

(a) The maps $\mathfrak L_r$ for data near the diagonal ones and small $r$, and the points
$\mathfrak p_P$, are $C^1$-close to those of the diagonal limit: for $r=0$ by the continuity of the
slow objects in $(G,b)$, for $r>0$ by the convergence above. Hence the composition of
$\mathfrak L_r$ with the projection to $(\zeta_S,\zeta^+_U)$ is a diffeomorphism onto a ball of a fixed
radius, and the graph has the stated form with $\mathfrak F$ close in $C^1$ to $\mathfrak F_0$;
on a small ball $\mathrm{Lip}\,\mathfrak F\le\nu_\star$. Since $\mathfrak p_P$ is a fixed point,
$\mathfrak F(0)=0$. The smallness of $\tau_w$ is needed for the slow systems only, so $\tau_{\mathrm c}$ and
$\rho_3$ are absolute; $r_5$ is a node constant.

(b) For a fixed $\zeta_{S,0}$ the map which sends a sequence $(\zeta_{S,i+1},\zeta_{U,i})_{i\ge0}$ to
$(\mathfrak F(\zeta_{S,i},\zeta_{U,i+1}))_{i\ge0}$ is a contraction with the constant $\nu_\star$ in the
uniform norm on the closed ball of radius $\rho_3$, and also in the norm with the weight
$e^{\alpha i}$ for $e^\alpha\nu_\star<1$; so its fixed point tends to zero exponentially. The map
is continuously differentiable in the uniform norm, by the uniform continuity of $D\mathfrak F$
on the compact ball, so the fixed point depends on $\zeta_{S,0}$ and on $\mathfrak F$ continuously
in $C^1$. For $r>0$ the pairs are consecutive links of one orbit of $\mathcal R_+$, which tends
to $\mathfrak p_P$; so the beginning lies on the stable manifold of $P_r$. In the diagonal limit
the linearization at $0$ gives $\zeta_{U,i}=e^{-\mathsf A}[\zeta_{U,i+1}]^u$, whose only bounded solution
is zero; hence $D\mathfrak t^s(0)=0$ there. The unstable disc is obtained from the sequences
indexed by $i\le0$ with $\zeta_{U,0}$ given.
\end{proof}

\begin{proposition}[the connections between $P$ and $C_s$]\label{prop:wl-PC}
There is an absolute number $\tau_{\mathrm d}(\epsilon_\star)\in(0,\tau_{\mathrm c}(\epsilon_\star)]$, and for data
with $\tau_w\le\tau_{\mathrm d}$ a node constant $r_6\in(0,r_5]$, such that for $0<r\le r_6$ and
$\epsilon=\epsilon_\star$ there are a connection from $C_s$ to $P_r$ and a connection from $P_r$ to
$C_s$, both transverse in the level; here $C_s$ is considered modulo the shifts of the lift.
\end{proposition}

\begin{proof}
\emph{The traces of $C_s$.} By Proposition~\ref{prop:wl-C}(c) the trace of the unstable manifold
of $C_s$ on $\Sigma_+\cap\{g\}$ near $\mathcal M$ is the set of the points $(\mathsf a,y,p)$ with
$\pi_u(\mathsf a,y,p)\in W^u_{\mathcal M}(C_s)$. By Lemma~\ref{lem:wl-centre}(c) the map $\pi_u$
converges in $C^1$ to $(X,y,p)\mapsto(y,p)$ as $r\to0$, and $W^u_{\mathcal M}(C_s)$ converges in
$C^1$ to the unstable manifold of $C_s^\flat$ for the slow flow; for the diagonal data the latter
is, near $O$, the set of the points with $(y_\perp,p_\perp)$ on the unstable manifold of the
transverse saddles and $p_1$ determined by the level, which is a disc through $O$ with the
tangent space $\mathfrak l_-\oplus E^u=E_U$, since $O$ lies on $C_s^0$ at $y_1=-\frac12b_1$ and the
transverse energies have zero differential at the saddles. In the same way the trace of the
stable manifold of (the next copy of) $C_s$ on $\Sigma_-$ converges to a disc through the point
$(\frac12b_1,z_*;u_g(\frac12b_1),0)$ with the tangent space $\mathfrak l_+\oplus E^s$, in the
coordinates of that point; its image under the inverse of the outer map and the change of the
lift, which converge in $C^1$ to the shift by $-b$, is a disc through $O$ with the tangent
space $E_S$.

\emph{The intersections.} In the diagonal slow limit the unstable trace of $C_s$ and the stable
disc of $P$ of Lemma~\ref{lem:wl-free-link}(b) pass through $O$ with the complementary tangent
spaces $E_U$ and $E_S$; so do the stable trace of $C_s$ and the unstable disc of $P$, with the
tangent spaces $E_S$ and $E_U$. Two $C^1$ discs of complementary dimensions which intersect
transversally at a point have, after a $C^1$-small perturbation, exactly one intersection point
nearby, and the intersection is transverse. By the continuity in $(G,b)$ of the slow objects and
the $C^1$ convergence as $r\to0$, this holds for $\|G-\diag(s)\|+|b_\perp|\le\tau_{\mathrm d}$ and
$r\le r_6$. A transverse intersection of the trace of the unstable manifold of $C_s$ with the
stable disc of $P_r$ in the level section is a point of a connection from $C_s$ to $P_r$, and
adding the direction of the flow we obtain the transversality in the level; the second
connection is obtained in the same way.
\end{proof}

In Section~\ref{sec:longpass} the connections were obtained only at one exponentially small
strength, by a comparison of traces. Here the ratio $\epsilon=\epsilon_\star$ is a fixed number,
and the transversality comes from the angle between $\mathfrak l_+$ and $\mathfrak l_-$, which is of order
$\epsilon_\star\kappa^2$; this angle, and the gap $1-e^{-2\pi\sqrt{\epsilon_\star}}$ of the
contraction, determine how small the tolerance $\tau_{\mathrm d}$ must be. This is why $\tau_w$ is
decreased after the choice of $\epsilon_\star$.

\subsection{Summary and the order of the choices}\label{ss:wl-summary}
We put
\begin{gather*}
 \epsilon_w=\tfrac12\,\epsilon_c,\qquad
 \tau_{\mathrm b}=\tau_{\mathrm d}(\epsilon_w),\\
 r_c(\eta)=\sqrt{d\eta/\epsilon_c},\qquad
 r_w(\eta)=\sqrt{d\eta/\epsilon_w}=\sqrt2\,r_c(\eta).
\end{gather*}
Then $\epsilon_w<\epsilon_c\le b_-^2/(256\pi)^2<b_-^2$, and for $r_c\le r\le r_0$ the ratio
$\epsilon=d\eta/r^2$ lies in $[d\eta/r_0^2,\epsilon_c]$.

\begin{proposition}[the rotations near the old saddle and the cycle $C_s$]\label{prop:wl-summary}
Let $l\ge2$, $s$, $b_\pm$ and $\kappa$ be given, let the data satisfy \ref{B1} with
$\tau_w\le\tau_{\mathrm b}$ and \ref{B2}, and let $\Psi=0$. There are node constants $r_0>0$ and
$\eta_4>0$ such that for $0<\eta\le\eta_4$ and $\sigma=\pm1$:
\begin{enumerate}[label=\textup{(\alph*)},leftmargin=*]
\item the cycles $P^\sigma_r$, $r_c(\eta)\le r\le r_0$, form an analytic family of simple cycles
with the winding $(\sigma,0)$, hyperbolic in their levels, which is parametrized by the level,
has a twist, with $d\mathcal T/d\mathcal E$ of the sign $-s_1$, and for $\frac12r_0\le r\le r_0$
coincides with the family $\gamma^\sigma(e)$ of Proposition~\ref{prop:wall-regular}, so that
it continues the family $\gamma^\sigma(e)$, $e\ge e_\flat$, with the mark \eqref{eq:wl-mark};
the level of
$P^\sigma_r$ is $\frac{r^2}d(g_0+O(\epsilon)+O(r))$;
\item for every $r\in[r_c(\eta),r_0]$ the assertions (b), (c), (d) of
Proposition~\ref{prop:wl-windows} and Proposition~\ref{prop:wl-facts} hold for $P^\sigma_r$;
\item let $P^\sigma=P^\sigma_{r_w(\eta)}$ and let $\mathcal E_P$ be its level. In the level
$\mathcal E_P$ there is a simple cycle $C_s^\sigma$ with the winding $(0,-\sigma \mathbf e_1)$,
hyperbolic in its level, without multipliers which are negative real numbers, and belonging to
an analytic family of such cycles with a twist, parametrized by the levels in a compact interval
which contains $\mathcal E_P$ in its interior; and there are a
connection from $P^\sigma$ to $C_s^\sigma$ and a connection from $C_s^\sigma$ to $P^\sigma$, both
transverse in the level. The cycle $C_s^\sigma$ is a graph over the angle $z_1$, on which the
estimates \eqref{eq:wall-saddle-end} hold, with $\epsilon_w$ as above and a node constant $c_1$,
together with the first derivatives with respect to $z_1$.
\end{enumerate}
\end{proposition}

\begin{proof}
For $\sigma=1$: let $r_0$ be the number of Proposition~\ref{prop:wl-windows}, decreased so that
Lemma~\ref{lem:wl-junction} applies. Choose $\eta_4$ so small that $r_c(\eta_4)<\frac12r_0$,
$\eta_4\le\eta_3$, and $r_w(\eta_4)\le r_6$, where $r_6$ is the number of
Proposition~\ref{prop:wl-PC} with $\epsilon_\star=\epsilon_w$. Then (a) is
Proposition~\ref{prop:wl-cycles}(b),(c), Lemma~\ref{lem:wl-junction} and
Proposition~\ref{prop:wl-windows}(b), since $\epsilon\le\epsilon_c$ for $r\ge r_c$; (b) is
Propositions~\ref{prop:wl-windows} and~\ref{prop:wl-facts}. For (c) we take the cycle $C_s$ of
Proposition~\ref{prop:wl-C} with $\epsilon_\star=\epsilon_w$ and $r=r_w$, which is admissible
because $\tau_w\le\tau_{\mathrm b}$, $r_w\le r_6\le r_4$ and $\epsilon_w\le\epsilon_c$; the connections are
given by Proposition~\ref{prop:wl-PC}. By Proposition~\ref{prop:wl-C}(b) the cycle $C_s$
belongs to the family of the cycles of the levels $\frac{r_w^2}dg'$,
$|g'-g_{\mathrm{cyc}}(1)|\le\frac12\tau_C(\epsilon_w)$, an interval which contains $\mathcal E_P$
in its interior, and no multiplier of these cycles is a negative real number. On $C_s$ we have $|X|+|v|\le Cr_w^2\epsilon_w=Cd\eta$,
and $x=X$, $I+b\cdot J=v/A$, which gives the first estimate of \eqref{eq:wall-saddle-end}. In the
units of Theorem~\ref{thm:wall} the momenta are $p/\sqrt{\epsilon_w}$, and
$z_1=y_1+b_1X$, $z_\perp=y_\perp+b_\perp X$ with $X=O(\eta)$ together with the derivatives
along $C_s$; so $C_s$ is a graph over $z_1$, and Proposition~\ref{prop:wl-C}(d) gives the other
two estimates of \eqref{eq:wall-saddle-end}, with $\frac1{64}+\frac1{128}<\frac1{32}$, after
decreasing $\eta_4$ so that the terms $O(\eta)$ are less than $\frac1{128}$.

For $\sigma=-1$ we apply the case $\sigma=1$ to the reflected model and transform the
results back by $(x,I,z,J)\mapsto(-x,-I,-z,-J)$. The winding $(1,0)$ becomes $(-1,0)$ and
$(0,-\mathbf e_1)$ becomes $(0,\mathbf e_1)=(0,-\sigma \mathbf e_1)$; the momentum $p_1/\sqrt{\epsilon_w}$, close to
$-s_1b_1/\sqrt{\epsilon_w}$, becomes close to $s_1b_1/\sqrt{\epsilon_w}=-\sigma
s_1b_1/\sqrt{\epsilon_w}$; the point $z_*$ is invariant modulo $\Z^{l-1}$ under $z\mapsto-z$,
since $z_{*i}\in\{0,\frac12\}$; and the remaining quantities in \eqref{eq:wall-saddle-end}
change at most their signs. The reflection is symplectic and maps cycles onto cycles,
conjugating their return maps, so it preserves the multipliers. The reflected profile has the
same constants, and the node constants are taken as the minima over the two orientations.
\end{proof}

\begin{remark}[the order of the choices]\label{rem:wl-order}
The constants of this section are chosen in the following order.
\begin{enumerate}[label=\textup{(\arabic*)},leftmargin=*]
\item \emph{Absolute numbers}, depending only on $l$, $s$, $b_\pm$, $\kappa$: the
preliminary tolerance $\tau_{\mathrm a}$ (Lemmas~\ref{lem:wl-W}, \ref{lem:wl-free}(d),
\ref{lem:wl-limit-field} and the condition \ref{X3disc} in Section~\ref{ss:wl-windows}); the
numbers $\epsilon_0$, $\epsilon_1$, $\rho_c$, $\varphi_0$,
$\rho_m$ (fixed in Lemma~\ref{lem:wl-link} and decreased in Lemma~\ref{lem:wl-free}), $\mathsf
p_1$, $c_\lambda$, $\rho_2$; the numbers $h_*$, $\vartheta_*$, $c$, $C$, $\rho_O$ and $C_X$ of
the windows of Section~\ref{ss:wl-windows}; the numbers $C_\chi$, $C_1$ and $\vartheta_w$; the
threshold $\epsilon_c$ of Proposition~\ref{prop:wl-windows}, which is obtained by the
contradiction argument and satisfies $\sqrt{\epsilon_c}\le b_-/(256\pi)$; then
$\epsilon_w=\frac12\epsilon_c$; and only then the numbers $\tau_C(\epsilon_w)$,
$\tau_{\mathrm c}(\epsilon_w)$, $\rho_3(\epsilon_w)$ and the final tolerance $\tau_{\mathrm
b}=\tau_{\mathrm d}(\epsilon_w)\le\tau_{\mathrm c}(\epsilon_w)\le\tau_C(\epsilon_w)\le
\tau_{\mathrm a}$. The
decrease of the tolerance does not affect $\epsilon_c$, which was obtained for all data with
$\tau_w\le\tau_{\mathrm a}$. In Theorem~\ref{thm:wall} the number $\tau_w$ is at most $\tau_{\mathrm b}$, and
$\epsilon_w$ is the number above.
\item \emph{Node constants}, depending in addition on $A,d,G,b,V$: the size $\mathsf a$ of
the sections, which satisfies the conditions of Lemma~\ref{lem:wl-bvp} and
$\mathsf a\le\rho_1'$ with the number $\rho_1'$ of Lemma~\ref{lem:wl-centre}; the thresholds
$r_*$ of Lemma~\ref{lem:wl-bvp} and $r_{\mathcal M}$ of Lemma~\ref{lem:wl-centre}; the
thresholds $r_1\le r_*$, $r_2,r_3,r_0^\sharp$; the number $r_0$ of
Proposition~\ref{prop:wl-windows}, decreased for Lemma~\ref{lem:wl-junction}; the numbers
$r_4\le\min\{r_0,r_{\mathcal M}\}$, $r_5,r_6$; and all the constants $C$, $c_1$, $c_{\mathrm o}$.
\item \emph{The strength}: $\eta_4$ depends on the node constants and on $\epsilon_w$; for
$0<\eta\le\eta_4$ the range of the family is $r_c(\eta)\le r\le r_0$, the cycle $P^\sigma$ is
taken at $r=r_w(\eta)$, and its level is $\mathcal E_P=\frac{r_w^2}dg_{\mathrm{cyc}}(1)$. The
neighbourhoods $\mathcal N_r$ and the numbers $\delta_r$ of Proposition~\ref{prop:wl-facts}(c),
and hence the admissible size of a correction, depend on $\eta$ and on all the previous
choices, but not on the family of corrections.
\end{enumerate}
No lower bound for the splitting in the windows, uniform with respect to the data or to
$\eta$, has been obtained or used: the zeros of\/ $\mathsf g$ come from the exactness of the
step, through Proposition~\ref{prop:window}.
\end{remark}

\section{The correction for the wall model}\label{sec:wall-correction}

We complete the proof of Theorem~\ref{thm:wall}. The scheme is that of
Section~\ref{sec:correction}: for\/ $\Psi=0$ the cycles and the windows have been
constructed in Sections~\ref{sec:wall-regular}--\ref{sec:wall-long}; the multiple
intersections are described by the condition \eqref{eq:M} for the functions $g$ of finitely
many windows; a correction supported near one passage of an orbit moves the three
quantities in \eqref{eq:M} independently; and a count of dimensions shows that almost every
small correction from a suitable finite-dimensional space removes all the multiple
intersections at once.

\subsection{The setting}\label{ss:wc-setting}
Let the signs $s$, the numbers $b_\pm$ and $\kappa$ be given. The tolerance of
Theorem~\ref{thm:wall} is any number $\tau_w>0$ which satisfies \eqref{eq:wall-tolerance-1},
the inequality $\tau_w\le\tau_{\mathrm b}$ of Section~\ref{ss:wl-summary} and, if all the
signs are $-1$, the condition \eqref{eq:wm-tolerance}; the number $\epsilon_w$ is the one
defined in Section~\ref{ss:wl-summary}. Both depend only on $l$, $s$, $b_\pm$ and
$\kappa$. Let $A,d,G,b,V$ satisfy \ref{B1}, \ref{B2}. We fix the number $r_0$ of
Proposition~\ref{prop:wl-summary}, the mark $e_\flat$ of \eqref{eq:wl-mark} and, if all the
signs are $-1$, the numbers $\ell_\pm$, the windows\/ $\mathsf I_\iota$ of
Lemma~\ref{lem:wm-loop-limit} and\/ $\mathsf I_{\mathrm{io}}$, $\mathsf I_{\mathrm{oi}}$ of
Section~\ref{ss:wm-links}, the numbers $\epsilon_\ell$ and $\tau_1$ of
Proposition~\ref{prop:wm-summary} for\/ $\Psi=0$, and a number $\epsilon_*\in(0,e_*-e_\flat)$
so small that $\mathcal E_0(e)<\mathcal E_*+\tau_1^2$ for\/ $|e-e_*|\le\epsilon_*$. Let
$\tau_0>0$ be the number with
$2\tau_0^2=\min\{\mathcal E_0(e_*-\epsilon_*),\mathcal E_0(e_*+\epsilon_*)\}-\mathcal E_*$.
Then the ranges of the levels of Propositions~\ref{prop:wall-rotations}
and~\ref{prop:wm-summary} overlap, and the levels of the cycles of
Proposition~\ref{prop:wall-rotations} are not less than $\mathcal E_*+2\tau_0^2$. Let
$\eta_0$ be less than the thresholds of Proposition~\ref{prop:wall-rotations}, of
Proposition~\ref{prop:wm-summary} with this number $\tau_0$ in its assertion \textup{(a)},
and of Proposition~\ref{prop:wl-summary}, all for\/ $\Psi=0$, and than
$\frac1{4l}\max|V|$. If all the signs are $-1$, we also require that
\[
 \mathcal E_*+(\ell_0+\epsilon_\ell)\,\eta^{2/3}<\mathcal E_P<0\qquad(0<\eta\le\eta_0)
\]
for both signs $\sigma$, where $\mathcal E_P$ is the level of the cycle $P^\sigma$ of
Proposition~\ref{prop:wl-summary}(c); this is possible because
$\mathcal E_P=\frac{\eta}{\epsilon_w}\,g_{\mathrm{cyc}}(1)$, where the level
$g_{\mathrm{cyc}}(1)$ of $P^\sigma$ in the units of Section~\ref{sec:wall-long} is bounded and
has the sign $s_1=-1$ by \textup{(T1)} of Lemma~\ref{lem:wl-thresholds} (for $\sigma=-1$ after
the reflection of Section~\ref{ss:wl-coordinates}); so $\mathcal E_P<0$ and $\mathcal E_P\to0$
as $\eta\to0$, while $\mathcal E_*<0$. In particular $\mathcal E_t<\mathcal E_P<0$ for the level
$\mathcal E_t$ defined below. Finally,
$\eta_0$ satisfies the conditions of smallness of the proof of
Lemma~\ref{lem:wc-multipliers} below; all these conditions depend only on the data and on the
choices made above. We fix a strength $\eta\in(0,\eta_0]$ and a cut
$e_{\mathrm{cut}}\ge e_1$, where $e_1$ is the number of
Proposition~\ref{prop:wall-rotations}, and denote by\/ $\mathsf H_0$ the Hamiltonian
\eqref{eq:wall-H} with\/ $\Psi=0$. The statements of
Sections~\ref{sec:wall}--\ref{sec:wall-long} were formulated also for corrections of the
form $\eta\Psi_1$; below they are used only for\/ $\Psi=0$. The corrections are treated as
small perturbations of the model with the fixed strength, by Lemma~\ref{lem:wc-persist}
below, whose proof repeats the arguments of those sections at the fixed strength.

As in Section~\ref{ss:corr-setting}, a \emph{family of corrections} is a family
$\mathsf H_\theta=\mathsf H_0+U_\theta$, $U_\theta=\sum_{j\le m}\theta_jU_j$, with functions
$U_j$ on $\T^{l+1}$; but now we require more smoothness, because the constructions of
Sections~\ref{sec:wall-minimum} and~\ref{sec:wall-long} use up to $30$ derivatives of the
return maps: the norms of the functions $U_j$ in $C^{32}$ do not exceed one, and\/
$|\theta|=\|U_\theta\|_{C^{32}}$. The thresholds below depend on $\eta$ and
$e_{\mathrm{cut}}$, but neither on the functions $U_j$ nor on their number. For a finite
set\/
$\mathsf S\subset\Z^{l+1}$ the space of the real trigonometric polynomials with the spectrum
in $\mathsf S\cup(-\mathsf S)$ is denoted by $\mathfrak T_{\mathsf S}$.

For $\theta=0$ and each $\sigma$ we have the following families of cycles. Let
$\mathcal E_P$ be the level of the cycle $P=P^\sigma$ of
Proposition~\ref{prop:wl-summary} and
$\mathcal E_{\mathrm{cut}}=\mathcal E_0(e_{\mathrm{cut}})$; recall that $P^\sigma$ is the
long rotation $P^\sigma_r$ with $r=r_w(\eta)$. If $s_1=1$, the long rotations $P^\sigma_r$,
$r_w(\eta)\le r\le r_0$, and the cycles $\gamma^\sigma(e)$,
$e_\flat\le e\le e_{\mathrm{cut}}$, form one family with the levels in
$[\mathcal E_P,\mathcal E_{\mathrm{cut}}]$; indeed, by
Proposition~\ref{prop:wl-summary}(a) the level of $P^\sigma_r$ is a monotone function of $r$
with the sign $s_1$, and the two kinds of cycles coincide on the common part of their
ranges. The long rotations with $r_c(\eta)\le r<r_w(\eta)$ continue the family beyond the
level $\mathcal E_P$; they are not needed for the theorem, but they show that the level
$\mathcal E_P$ is an interior point of the range of the family. If all the signs are $-1$,
the long rotations with $r_w(\eta)\le r\le r_0$ and the cycles of the inner part of the
branch form the inner family, with the levels in
$[\mathcal E_t,\mathcal E_P]$, and the cycles of the outer part form the outer family, with
the levels in $[\mathcal E_t,\mathcal E_{\mathrm{cut}}]$, where
$\mathcal E_t=\mathcal E_*+\ell_-\eta^{2/3}$; near the turning point the two families are
those of Proposition~\ref{prop:wm-summary}. On the overlaps of the ranges of the different
constructions the cycles coincide: for the long rotations and the regular ones this was
shown after Lemma~\ref{lem:wl-junction}, and for the regular rotations and the cycles near
the turning point it is the last assertion of Proposition~\ref{prop:wm-summary}(a). All these cycles are
simple, have the winding $(\sigma,0)$ and are hyperbolic in their levels, none of their
multipliers is a negative real number (Lemma~\ref{lem:wc-multipliers} below), and each family
is analytic, is parametrized by the level and has a twist. We denote by $\gamma(\mathcal E)$
the cycle of the level $\mathcal E$ of a family and by $\mathcal I$ the interval of its
levels. Finally, the cycle $C_s^\sigma$ of Proposition~\ref{prop:wl-summary}(c) belongs to the
analytic family of cycles of that proposition, which we call the \emph{saddle family}; we
denote by\/ $\mathcal I_C$ the compact interval of its levels, which contains $\mathcal E_P$ in
its interior, and by $C_s^\sigma(\mathcal E)$ its cycles, so that
$C_s^\sigma=C_s^\sigma(\mathcal E_P)$. The parts of the branch which are treated by the
constructions of Sections~\ref{sec:wall-regular}--\ref{sec:wall-long} are shown in
Figure~\ref{fig:wall-branch}.

\begin{lemma}[multipliers]\label{lem:wc-multipliers}
For $\theta=0$ and each $\sigma$, no multiplier of a cycle of the families above or of a cycle
of the saddle family is a negative real number.
\end{lemma}

\begin{proof}
The multipliers of a cycle are the eigenvalues of the derivative, at the point of the cycle,
of the return map of a local section of the flow in its level; they do not depend on the
section. The conditions of smallness on $\eta_0$ imposed below depend only on the data and on
the choices made in the first paragraph of this section.

\emph{1. The rotations which cross the section $\{x=0\}$ in a fixed compact set.} Let
$e_1''=\max\{e_1,e_*+1\}$, where $e_*=0$ if $s_1=1$, and let\/ $\mathsf K_e$ be the set of the
numbers $e\in[\frac12e_{\mathrm{in}}(\frac12r_0),e_1'']$ with $|e-e_*|\ge\epsilon_*$ if all the
signs are $-1$, where $e_{\mathrm{in}}$ is the function of Section~\ref{ss:wl-cycles}; it is a
compact set which does not contain the turning point, and
$\frac12e_{\mathrm{in}}(\frac12r_0)<e_\flat$. By Proposition~\ref{prop:wall-regular}(a),
applied to\/ $\mathsf K_e$, if $\eta_0$ is small, then for $\eta\le\eta_0$ the cycles
$\gamma^\sigma(e)$, $e\in\mathsf K_e$, cross the section $\{x=0\}$ at points $(z,J)$ such that
$(\mathcal E_0(e),J)$ lies in a compact set\/ $\mathsf K$ of pairs $(\mathcal E,J)$ with
$\mathcal E-\frac12J\cdot DJ>0$, which does not depend on $\eta$; by the uniqueness in that
proposition, for the labels $e\ge e_\flat$ these are the cycles of the families. If all the
signs are $-1$, we include in\/ $\mathsf K$ the points of the cycles of
Proposition~\ref{prop:wm-summary}(a): by Lemma~\ref{lem:wm-saddles} they lie in the domains of
the charts of Section~\ref{ss:wm-scalings}, where $|J-J_*|\le C\tau_1$ and
$\mathcal E-\frac12J\cdot DJ$ is close to $e_*$, as in the proof of
Lemma~\ref{lem:wm-expansions}. We also take $\eta_0$ less than the threshold
$\eta_1$ of Lemma~\ref{lem:wall-return}(b) for\/ $\mathsf K$ and so small that
$C\sqrt{\eta_0}\le\frac12$ for the constant $C$ of Lemma~\ref{lem:wall-return}(d). Then all the
multipliers of these cycles lie in the disc $|\mu-1|\le\frac12$.

\emph{2. The far end.} Let $e\ge e_1''$, and let\/ $\mathsf R=1/e$, $\mathsf s=\eta/e$ be the
parameters of Section~\ref{ss:wall-far}. The change $J=\sqrt e\,\mathsf j$ of the momenta
conjugates the return map of the section $\{x=0\}$ of the level $\mathcal E_0(e)$ to the
return map of the rescaled system on its level, so the multipliers are those of the rescaled
return map. By Proposition~\ref{prop:wall-far}(a), applied with $e_1'=e_1''$, for
$\eta\le\mathsf s_1e_1''$ the cycle $\gamma^\sigma(e)$ corresponds to the fixed point
$(z_c,\mathsf j_c)$ of the rescaled return map, which is analytic in $(\mathsf R,\mathsf s)$ up
to $\mathsf R=\mathsf s=0$; hence these fixed points lie in a compact set. By the proof of that
proposition, which repeats the proof of Proposition~\ref{prop:far}(a),
Lemma~\ref{lem:wall-return} holds for the rescaled system, with\/ $\mathsf s$ in place of $\eta$,
uniformly for $0\le\mathsf R\le1/e_1''$. By Lemma~\ref{lem:wall-return}(d), applied to the
rescaled system, the multipliers satisfy
$|\mu-1|\le C'\sqrt{\mathsf s}\le C'\sqrt{\eta/e_1''}$ with a constant $C'$ which depends only
on the data. We take $\eta_0\le\mathsf s_1e_1''$ and $C'\sqrt{\eta_0/e_1''}\le\frac12$.

\emph{3. The long rotations.} For a cycle $\gamma$ which is hyperbolic in its level let
$\pi_s(\gamma)$ be the product of its multipliers of modulus less than one, counted with their
multiplicities. It is the determinant of the restriction of the derivative of a return map to
the sum of the generalized eigenspaces of these multipliers, which is a real invariant
subspace; so $\pi_s(\gamma)$ is real and different from zero. Along a family of cycles which
are hyperbolic in their levels and depend continuously on a parameter, $\pi_s$ is continuous:
near every value of the parameter the cycles cross a fixed local section at points which depend
continuously on the parameter; the derivatives of the return maps at these points, written in
coordinates on the level sections which depend continuously on the level, are continuous; and,
since no eigenvalue lies on the unit circle, the spectral projection onto the sum of the
generalized eigenspaces of the eigenvalues inside the unit circle is given by an integral over
this circle and depends continuously on the parameter. Hence $\pi_s$ has a constant sign along
such a family.

Consider the family $P^\sigma_r$, $r_c(\eta)\le r\le r_0$, of
Proposition~\ref{prop:wl-summary}(a). By Proposition~\ref{prop:wl-summary}(b) and
Proposition~\ref{prop:wl-windows}(b), the multipliers of $P^\sigma_r$ are $2l-2$ numbers in the
disc $|\mu-1|\le\frac12$ and the two real multipliers $\mu^s(r)$, $\mu^u(r)$ of the lines $N^s$,
$N^u$, with $|\mu^s(r)|<1<|\mu^u(r)|$. The product of the multipliers in the disc which have
modulus less than one is positive: the real ones are positive, and the others form pairs of
conjugate numbers with equal multiplicities. Hence $\pi_s(P^\sigma_r)$ has the sign of
$\mu^s(r)$. For
$r=\frac12r_0$ the cycle $P^\sigma_r$ is the regular rotation $\gamma^\sigma(e)$ with
$e=e_{\mathrm{in}}(\frac12r_0)+o(1)$ as $\eta\to0$, by Lemma~\ref{lem:wl-junction}, applied for
$\sigma=-1$ to the reflected model, and Proposition~\ref{prop:wl-summary}(a). For small $\eta_0$
this label lies in\/ $\mathsf K_e$, since
$\frac12e_{\mathrm{in}}(\frac12r_0)<e_{\mathrm{in}}(\frac12r_0)<e_\flat$; so by Step~1 all the
multipliers of this cycle lie in the disc $|\mu-1|\le\frac12$, and $\pi_s>0$. Therefore
$\pi_s(P^\sigma_r)>0$, and $\mu^s(r)>0$, for all $r$. The return map of the level section
preserves the restriction of the symplectic form, so the product of all its multipliers is one,
and the product of the multipliers of modulus greater than one is $1/\pi_s>0$; in the same way
we get $\mu^u(r)>0$. Thus no multiplier of the long rotations is a negative real number.

\emph{4. The saddle family.} This is Proposition~\ref{prop:wl-summary}(c).

The cycles of the families are covered by Steps~1--3: the regular cycles with the labels
$e\le e_1''$ and, if all the signs are $-1$, the cycles near the turning point by Step~1, the
regular cycles with $e\ge e_1''$ by Step~2, and the long rotations by Step~3.
\end{proof}

\begin{lemma}[continuation]\label{lem:wc-cycles}
There is $\varrho_1>0$ such that for every family of corrections and\/
$|\theta|\le\varrho_1$ every cycle $\gamma(\mathcal E)$, $\mathcal E\in\mathcal I$,
continues to a cycle $\gamma_\theta(\mathcal E)$ of the level $\mathcal E$ of\/
$\mathsf H_\theta$ with the same properties, including the absence of multipliers which are
negative real numbers, depending continuously on
$(\mathcal E,\theta)$ with the derivatives of the first order and analytically on
$\mathcal E$ for analytic $U_j$. The cycles $C_s^\sigma(\mathcal E)$, $\mathcal E\in\mathcal
I_C$, of the saddle family continue in the same way, with the same properties and a twist, and
the two transverse connections between $C_s^\sigma$ and $P^\sigma$ continue as well, on the
level $\mathcal E_P$.
\end{lemma}

\begin{proof}
The proof of Lemma~\ref{lem:corr-cycles} applies: a cycle which is hyperbolic in its level
is a fixed point of a return map without multipliers equal to one, the intervals of the
levels are compact, and the properties are expressed by strict inequalities and by open
conditions. In particular, the absence of multipliers in $(-\infty,0]$, which holds for
$\theta=0$ by Lemma~\ref{lem:wc-multipliers}, is an open condition on the derivative of the
return map at the fixed point, and this derivative depends continuously on
$(\mathcal E,\theta)$. The thresholds do not depend on the family, because the return maps and
their derivatives depend on the family only through the function $U_\theta$, whose norm in
$C^{32}$ is $|\theta|$.
\end{proof}

\subsection{Window charts}\label{ss:wc-charts}
A \emph{window chart} consists of a sign $\sigma$, a number $x_0$, a canonical window
$(\mathsf a,\mathsf p)$, $\mathsf a=(\mathsf q,\mathsf y)$, on an open set of the variables
$(z,J)$, a compact interval\/ $\mathsf I$ of the variable $\mathsf q$, a ball of the
variable $\mathsf y$, a compact interval $\mathcal I'$ of levels, a number $\varrho>0$, and
two maps
\[
 \mathsf p=u(\mathsf a,\mathcal E,\theta),\qquad\mathsf p=v(\mathsf a,\mathcal E,\theta),
\]
defined for every family of corrections on a neighbourhood of the product of\/
$\mathsf B$, $\mathcal I'$ and $\{|\theta|\le\varrho\}$, where\/ $\mathsf B$ is the
product of\/ $\mathsf I$ and of the ball, and of class $C^3$ there with bounds which do not
depend on the family, with the following properties. For every $(\mathcal E,\theta)$ the
points of the section $\{x=x_0\}$ of the level $\mathcal E$ of\/ $\mathsf H_\theta$, with
$\sigma\dot x>0$, whose coordinates in the window are
$(\mathsf a,u(\mathsf a,\mathcal E,\theta))$, $\mathsf a\in\mathsf B$, form a part of the
trace of the unstable manifold of a cycle $\gamma_1(\mathcal E,\theta)$, and the points
$(\mathsf a,v(\mathsf a,\mathcal E,\theta))$ form a part of the trace of the stable manifold
of a cycle $\gamma_2(\mathcal E,\theta)$; the cycles lie in the level, are hyperbolic in it
and depend continuously on $(\mathcal E,\theta)$; and each of the two parts is the image,
under the flow during a bounded time, of a part of the local unstable, respectively stable,
manifold of the cycle. Moreover, the function $B$ with
$\partial_{\mathsf a}B=u-v$ satisfies the assumptions made before \eqref{eq:g-def}, so
that the function
\[
 g=g(\mathsf q,\mathcal E,\theta)
\]
of \eqref{eq:g-def} is defined; it is of class $C^3$. The traces are Lagrangian, since the
manifolds of a cycle are invariant and the flow contracts them to the cycle in one
direction of time. A zero of $g(\cdot,\mathcal E,\theta)$ is a point of an orbit asymptotic
to $\gamma_1$ in the past and to $\gamma_2$ in the future; by Lemma~\ref{lem:g-zeros} the
two manifolds are transverse in the level along this orbit if the zero is simple. An
\emph{$M$-point} of the chart is a point $(\mathsf q,\mathcal E,\theta)$ at which
\eqref{eq:M} holds for the function $g(\cdot,\mathcal E,\theta)$.

Besides the window charts we use \emph{inner charts}. In
Sections~\ref{sec:wall-minimum} and~\ref{sec:wall-long} the intersections of the manifolds
of the cycles were found inside invariant submanifolds of the return maps, of dimension
two near the turning point and of dimension $2(l-1)$ near the old saddle. An inner chart is
given by such a submanifold, depending on $(\mathcal E,\theta)$, by arcs of the stable and
of the unstable manifold of the cycles inside it, and by a function
$g_{\mathrm{in}}(\mathsf q,\mathcal E,\theta)$ of class $C^3$ of one variable $\mathsf q$
in an interval and of the parameters: for a submanifold of dimension two it is the
splitting function of the two arcs in a canonical coordinate, and in general the function
\eqref{eq:g-def} of a canonical window inside the submanifold. The \emph{inner $M$-points}
are the points at which
$g_{\mathrm{in}}=\partial_{\mathsf q}g_{\mathrm{in}}=\partial_{\mathsf q}^2g_{\mathrm{in}}=0$.

The constructions of Sections~\ref{sec:wall-regular}--\ref{sec:wall-long} were made for
corrections which are trigonometric polynomials of the form $\eta\Psi_1$. At the fixed
strength they persist under arbitrary small corrections of class $C^{32}$, with bounds which
do not depend on the family.

\begin{lemma}[persistence at the fixed strength]\label{lem:wc-persist}
There is $\varrho_3\in(0,\varrho_1]$ such that for every family of corrections and\/
$|\theta|\le\varrho_3$ the following constructions, made in
Sections~\ref{sec:wall-regular}--\ref{sec:wall-long} for\/ $\Psi=0$ and the fixed $\eta$,
can be repeated for\/ $\mathsf H_\theta$ and the continued cycles of
Lemma~\textup{\ref{lem:wc-cycles}}, in the same coordinates and with the same cut-off
functions, and their conclusions hold:
\begin{enumerate}[label=\textup{(\alph*)},leftmargin=*]
\item the discs of Proposition~\textup{\ref{prop:wall-rotations}(b)}, obtained from the local
unstable and stable manifolds of the fixed points of the return maps by the same numbers of
iterations, with the property of Proposition~\textup{\ref{prop:wall-rotations}(d)}; in a fixed
canonical window of a disc pair for $\theta=0$ the discs are graphs over the box, their
function $g$ is defined, and the conclusions \textup{(c)--(e)} of
Proposition~\textup{\ref{prop:window}} hold;
\item if all the signs are $-1$, the inner charts of
Proposition~\textup{\ref{prop:wm-summary}(b), (c)}, with the conclusions \textup{(b)--(e)} of
that proposition;
\item the objects of Proposition~\textup{\ref{prop:wl-facts}(c)} for the long rotations
$P^\sigma_r$, $r_w(\eta)\le r\le r_0$, with the conclusions stated there.
\end{enumerate}
The objects obtained in this way, and their functions $g$ and $g_{\mathrm{in}}$, are of class
$C^3$ in all the variables, in $\mathcal E$ and in $\theta$, and each of their partial
derivatives of order at most three is bounded by a constant which does not depend on the
family.
\end{lemma}

\begin{proof}
The flow of\/ $\mathsf H_\theta$ is of class $C^{31}$ in the time, the point and $\theta$, and
the sections used in Sections~\ref{sec:wall-regular}--\ref{sec:wall-long} are transversal to
the flow on the relevant compact sets. Hence the return maps of the level sections, in the
coordinates used there, are of class $C^{31}$ in the point, $\mathcal E$ and $\theta$. As
$|\theta|\to0$ they converge in $C^{30}$ to the maps for $\theta=0$, uniformly with respect to
the family, because they depend on the family only through the function $U_\theta$, whose
norm in $C^{32}$ is $|\theta|$; and each of their partial derivatives with respect to $\theta$
of order at most three involves at most three of the functions $U_j$, whose norms are at most
one, so it is bounded independently of the family. The return maps are exact for every
Hamiltonian, by Lemma~\ref{lem:wall-return}(a).

For the fixed $\eta$ each of the constructions consists of finitely many steps of the
following kinds: hyperbolic fixed points of maps and their local invariant manifolds, with the
smooth dependence on parameters of Proposition~\ref{prop:saddle-step}(a), (b); invariant graphs
at fixed positive scales, given by Theorem~\ref{thm:maps} in Proposition~\ref{prop:wm-graph}
and by Lemma~\ref{lem:wl-mixed} in Proposition~\ref{prop:wl-graph}; images under a bounded
number of iterations; and solutions of equations by the implicit function theorem. Each step
can be repeated for maps which are close to the given ones in $C^{k'}$ with some $k'\le30$,
because its hypotheses hold with a margin: in Proposition~\ref{prop:wm-graph} the derivative of
the remainder is at most $\frac78\epsilon_0<\epsilon_0$, and the graph satisfies
$|\tilde\zeta|\le\frac12\varkappa$, so that it stays where the cut-off $\chi_\nu$ is equal to
one; in Proposition~\ref{prop:wl-graph} the remainders have $C^{13}$-norms at most
$\vartheta_w$, while Lemma~\ref{lem:wl-mixed} applies up to $2C_\chi\vartheta_w$; the
contractions in the proof of Lemma~\ref{lem:wm-fibres} have the constant $\frac12$; and the
derivatives used in the implicit function theorem are nondegenerate. The parameters
$(\mathcal E,\theta)$ are included in the central variables of Theorem~\ref{thm:maps} and of
Lemma~\ref{lem:wl-mixed} with zero increments \textup{(}Remark~\ref{rem:maps}(2)\textup{)},
after a rescaling which makes the derivatives of the remainders with respect to them small, as
in the proof of Proposition~\ref{prop:saddle-step}(b); by the uniqueness statements the objects
obtained in this way coincide with those for the fixed values of the parameters, and they are
of class $C^3$ in all the variables. A partial derivative of order at most three with respect
to $\theta$ does not change if the family is restricted to the at most three coordinates of
$\theta$ which it involves, and for the restricted family the factor of the rescaling depends
only on $\eta$; so these derivatives are bounded independently of the family. For the long
rotations this is the proof of Proposition~\ref{prop:wl-facts}(c). The return maps are of class
$C^{31}$, while Section~\ref{sec:wall-minimum} uses at most $k+2=12$ derivatives and
Section~\ref{sec:wall-long} at most $K_0=30$; so the smoothness suffices.

The conclusions follow from the exactness of the return maps and from strict inequalities,
which persist: for the windows by Remark~\ref{rem:window}(2); for the inner charts near the
turning point by the strict hypotheses of Lemma~\ref{lem:splitting} in
Proposition~\ref{prop:wm-loops}, by the inequalities of Proposition~\ref{prop:wm-links}(a), and
by Lemma~\ref{lem:wm-fibres}, which gives Lemma~\ref{lem:wm-full}; for the long rotations by
Proposition~\ref{prop:wl-facts}(c). The property $\sigma\dot x>0$ of
Propositions~\ref{prop:wall-rotations}(d) and~\ref{prop:wm-summary}(e) persists, because the
discs and the arcs are obtained from the local ones by the return maps of the section
$\{x=0\}$ and their inverses, which for small $\theta$ are defined on arcs of orbits with
$\sigma\dot x>0$.
\end{proof}

\begin{lemma}[the list of charts]\label{lem:wc-charts}
There are $\varrho_2\in(0,\varrho_1]$, finitely many window charts and finitely many inner
charts, defined for\/ $|\theta|\le\varrho_2$, with the following properties, for each
$\sigma$.
\begin{enumerate}[label=\textup{(\alph*)},leftmargin=*]
\item \emph{Loops.} For every family and every level $\mathcal E\in\mathcal I$ there is a
chart of the list with $\gamma_1=\gamma_2=\gamma_\theta(\mathcal E)$ and
$\mathcal E\in\mathcal I'$, a window chart or an inner chart, such that its function
$g$, respectively $g_{\mathrm{in}}$, has a zero for every $\theta$, and it has a simple zero
unless the chart has an $M$-point, respectively an inner $M$-point, at
$(\mathcal E,\theta)$.
\item \emph{The turn.} If all the signs are $-1$, the list contains two inner charts whose
interval of levels $\mathcal I'$ lies in $(\mathcal E_t,\mathcal E_P)$, in one of which
$\gamma_1$ is the cycle of the inner family and $\gamma_2$ the cycle of the outer one, and
in the other the roles are exchanged; in both,
$\partial_{\mathcal E}g_{\mathrm{in}}\ne0$, and for every $\mathsf q$ and $\theta$ the
function $g_{\mathrm{in}}$ has opposite signs at the two ends of\/ $\mathcal I'$.
\item \emph{From the inner charts to the manifolds in the level.} A simple zero of the
function $g_{\mathrm{in}}$ of an inner chart is a point of an orbit along which the
unstable manifold of $\gamma_1$ and the stable manifold of $\gamma_2$ are transverse in the
level. At a zero with $\partial_{\mathsf q}g_{\mathrm{in}}=0$ the traces of these two
manifolds on the section have exactly one common tangent line, which is tangent to the
inner arcs; and at an inner $M$-point the two inner arcs contain curves $c_u$, $c_s$
through the corresponding point with\/ $|c_u(t)-c_s(t)|=O(|t|^3)$ and $c_u'(0)\ne0$.
\item On the cycles, on the past half-orbits of the points of the unstable discs and arcs of
all the charts and on the future half-orbits of the points of the stable ones,
$\sigma\dot x>0$ at the times when $x$ lies in a set\/ $\mathsf X\subset\T$, which is the
whole circle for the charts of the rotations above the mark and of the turn, and the
interval\/ $|x-\frac12|\le\frac14$ for the charts of the long rotations. The past
half-orbits pass over\/ $\mathsf X$ infinitely many times; for\/ $\mathsf X=\T$ this means
that they make infinitely many full turns of the angle $x$.
\end{enumerate}
\end{lemma}

\begin{proof}
For $\theta=0$: for the rotations with $e\ge e_\flat$ and, if all the signs are $-1$, with\/
$|e-e_*|\ge\epsilon_*$, the window charts are given by
Proposition~\ref{prop:wall-rotations}(b), (d); for the cycles near the turning point the
inner charts, of dimension two, are given by Proposition~\ref{prop:wm-summary}, the property
(a) by its assertion (b), the property (b) by (c), the property (c) by (d), and the property
(d), with\/ $\mathsf X=\T$, by (e). The interval of the levels of the two charts of (b) is
$[\mathcal E_*+(\ell_0-\epsilon_\ell)\eta^{2/3},\mathcal E_*+(\ell_0+\epsilon_\ell)\eta^{2/3}]$; it
lies in $(\mathcal E_t,\mathcal E_P)$, because $\ell_0-\epsilon_\ell>\ell_-$ (in the proof of
Proposition~\ref{prop:wm-links} the fixed points of Lemma~\ref{lem:wm-saddles}(b) are used for
$|\ell-\ell_0|\le2\epsilon_\ell$, so that $\ell_0-2\epsilon_\ell\ge\ell_-$) and by the choice of
$\eta_0$ in Section~\ref{ss:wc-setting}. For the long rotations the inner charts, of dimension
$2(l-1)$, and the property (c) are given by Proposition~\ref{prop:wl-summary}(b), that is,
by Propositions~\ref{prop:wl-windows} and~\ref{prop:wl-facts}, and the property (d) by
Proposition~\ref{prop:wl-facts}(b). In an inner chart of
dimension two the two inner arcs are graphs over the abscissa whose difference vanishes to
the third order at an inner $M$-point, and these graphs are the curves of (c); in an inner
chart of a larger dimension the curves are the lifts to the two inner discs of the curve
$\mathsf y=Y(\mathsf q)$ of the base of the inner window, whose points differ by the vector
$(g_{\mathrm{in}}(\mathsf q),0)$. By the compactness of the intervals of the levels
finitely many charts suffice; for the long rotations we use finitely many values of $r$, with
the neighbourhoods $\mathcal N_r$ of Proposition~\ref{prop:wl-facts}(c). For a family of
corrections with\/ $|\theta|\le\varrho_3$ all the constructions persist, with the stated
smoothness and properties and with bounds which do not depend on the family, by
Lemma~\ref{lem:wc-persist}; we take $\varrho_2\le\varrho_3$ and $\varrho_2$ not larger than the
numbers $\delta_r$ of Proposition~\ref{prop:wl-facts}(c) for the chosen values of $r$.

It remains to pass from the windows of Proposition~\ref{prop:wall-rotations}(b), which are
canonical windows in the variables $(z,p)$, $J=J_c+\sqrt\eta\,p$, where the fixed point
$J_c$ depends on the level and on the correction, to windows in the variables $(z,J)$
which do not depend on them, as the definition of a window chart requires. (For the
rotations of the far end the variables are the same, because
$\sqrt e\cdot\sqrt{\mathsf s}=\sqrt\eta$ in the notation of Section~\ref{ss:wall-far}.) Let\/
$\Phi$ be the affine symplectic map of such a window, $(\mathsf a,\mathsf p)=\Phi(z,p)$, and
let $J_c^0$ be the value of $J_c$ at a reference level for $\theta=0$. The map
$(z,J)\mapsto(\tilde{\mathsf a},\tilde{\mathsf p})$ defined by
$(\tilde{\mathsf a},\tilde{\mathsf p}/\sqrt\eta)=\Phi(z,(J-J_c^0)/\sqrt\eta)$ is affine and
symplectic with respect to $dJ\wedge dz$, so it is a canonical window in the variables
$(z,J)$. For the levels close to the reference one and for small $\theta$ it differs from
the window of the proposition by the translation by a small vector
$(\delta\mathsf a,\delta\mathsf p)$, the image of $(0,(J_c-J_c^0)/\sqrt\eta)$ under the
linear part of\/ $\Phi$, and by the factor $\sqrt\eta$ of the momenta. Hence in the new
window the two discs are the graphs of the maps
$\sqrt\eta\,(u(\tilde{\mathsf a}-\delta\mathsf a)+\delta\mathsf p)$ and
$\sqrt\eta\,(v(\tilde{\mathsf a}-\delta\mathsf a)+\delta\mathsf p)$ over a slightly smaller
set, and their function \eqref{eq:g-def} is
$\sqrt\eta\,g(\tilde{\mathsf q}-\delta\mathsf q)$, where $\delta\mathsf q$ is the first
component of $\delta\mathsf a$. A translation of the abscissa which depends smoothly on
$(\mathcal E,\theta)$ and a constant factor preserve the zeros, their multiplicities and
the condition \eqref{eq:M}.
\end{proof}

\subsection{The rank of the variations}\label{ss:wc-rank}
Let
\[
 U_\eta(x,z)=V(x)+\eta\,Z(z),\qquad
 \mathsf q_l(\zeta)=\frac1A+(\zeta-b)\cdot D^{-1}(\zeta-b),\quad\zeta\in\R^l .
\]

\begin{lemma}[recovery of the velocity]\label{lem:wc-velocity}
Let two orbits of the same level $\mathcal E$ of\/ $\mathsf H_0$ pass over a curve
$z=\zeta(x)$, $x\in(x_1,x_2)$, of\/ $\T^{l+1}$ with the same sign of $\dot x$, in the sense
of Lemma~\textup{\ref{lem:velocity}}. If $\mathcal E-U_\eta\ne0$ at some point of the curve, the
two orbits coincide.
\end{lemma}

\begin{proof}
On an orbit, $J=D^{-1}(\dot z-\dot x\,b)$ and $A\,(I+b\cdot J)=\dot x$, so the kinetic
energy is $\frac1{2A}\dot x^2+\frac12(\dot z-\dot x\,b)\cdot D^{-1}(\dot z-\dot x\,b)$. For
an orbit over the curve, $\dot z=\dot x\,\zeta'(x)$, hence
$\frac12\,\dot x^2\,\mathsf q_l(\zeta'(x))=\mathcal E-U_\eta(x,\zeta(x))$, and the proof of
Lemma~\ref{lem:velocity} applies.
\end{proof}

Consider a window chart at $\theta=0$, a level $\mathcal E$ and a zero $\mathsf q_*$ of its
function $g(\cdot,\mathcal E,0)$; let\/ $\Gamma$ be the orbit of\/ $\mathsf H_0$ through the
corresponding point of the section. We assume \ref{V1} and \ref{V2} for this orbit and the
cycles $\gamma_1,\gamma_2$ of the chart, with the function $U_\eta$ of this section. Then
Lemma~\ref{lem:tube} holds, with the same proof, in which Lemma~\ref{lem:wc-velocity}
replaces Lemma~\ref{lem:velocity}: there are an interval $[x_1,x_2]\subset\mathsf X$, a
curve $z=\zeta(x)$ over it, which is the projection of an arc $\Gamma([t_1,t_2])$,
$t_2<0$, and a tube
$\mathsf U=\{x_1<x<x_2,\ |z-\zeta(x)|<\rho\}$ in $\T^{l+1}$ on whose closure
$\mathcal E-U_\eta\ne0$ and which does not meet the projections of the cycles nor the
projection of the remaining part of\/ $\Gamma$.

\begin{lemma}[rank three]\label{lem:wc-rank}
Under these assumptions there are three functions $W_j\in C^\infty(\T^{l+1})$ such that for
the family of corrections\/ $\mathsf H_0+\sum_j\theta_jW_j$ the function $g$ of the chart
satisfies
\begin{equation}\label{eq:wc-rank}
 \det\Bigl(\partial_{\theta_j}\partial_{\mathsf q}^{\,i-1}g\,(\mathsf q_*,\mathcal E,0)
 \Bigr)_{i,j=1,2,3}\ne0 .
\end{equation}
\end{lemma}

\begin{proof}
We follow the proof of Lemma~\ref{lem:rank}. The orbits of the unstable disc of the chart
through the points over the bases $\mathsf a$ close to
$\mathsf a_*=(\mathsf q_*,Y(\mathsf q_*))$ pass over $(x_1,x_2)$ once near the time interval
$[t_1,t_2]$, along curves $z=\zeta(x;\mathsf a)$, and do not meet the tube at other
negative times; the orbits of the stable disc do not meet it at positive times. For a
smooth function $W$ with the support in the tube the stable disc does not change, the
unstable discs for the Hamiltonians\/ $\mathsf H_0+\varepsilon W$ form a family of leaves
whose traces on the section are graphs over the base with a parametrization of class
$C^2$, by the implicit function theorem, and by Lemma~\ref{lem:g-variation}
\[
 \partial_\varepsilon g(\mathsf q,\mathcal E,\varepsilon)\big|_{\varepsilon=0}
 =-\frac{d}{d\mathsf q}\,F_W\bigl(\mathsf q,Y(\mathsf q)\bigr),\qquad
 F_W(\mathsf a)=\int_{x_1}^{x_2}W\bigl(x,\zeta(x;\mathsf a)\bigr)\,
 \frac{dx}{|\dot x(x;\mathsf a)|} .
\]
Let $\zeta_1(x)\in\R^l$ be the derivative with respect to $\mathsf q$ of
$\zeta(x;(\mathsf q,Y(\mathsf q)))$ at $\mathsf q=\mathsf q_*$. It does not vanish
identically on any interval. Otherwise on this interval the derivatives of the position and
of the slope of the curve would vanish, and by the relation in the proof of
Lemma~\ref{lem:wc-velocity} so would the derivative of the velocity; thus the derivative
with respect to $\mathsf q$ of the point of the leaf over a fixed $x$ would vanish. But the
flow maps the section $\{x=x_0\}$ of the level to the section over this $x$ by a
diffeomorphism, and the derivative of the point of the trace over
$(\mathsf q,Y(\mathsf q))$ is not zero, because the first coordinate of its base is
$\mathsf q$. Hence there are a point at which $\zeta_1\ne0$ and, decreasing the interval
$[x_1,x_2]$, a vector\/ $\mathsf n\in\R^l$ with\/ $\mathsf n\cdot\zeta_1(x)>0$ on this
interval.
With functions $\chi$ and $\omega$ as in the proof of Lemma~\ref{lem:rank} we put
\[
 W_j(x,z)=\chi(x)\,\omega\bigl(|z-\zeta(x)|\bigr)\,
 \frac{\bigl(\mathsf n\cdot(z-\zeta(x))\bigr)^j}{j!},\qquad j=1,2,3,
\]
in the tube and $W_j=0$ outside it. Along the curve of the bases
$\mathsf a=(\mathsf q,Y(\mathsf q))$ the number\/
$\mathsf n\cdot(\zeta(x;\mathsf a)-\zeta(x))$ vanishes at $\mathsf q=\mathsf q_*$, where its
derivative is\/ $\mathsf n\cdot\zeta_1(x)$. Hence the
derivative of order $i$ of $F_{W_j}(\mathsf q,Y(\mathsf q))$ at $\mathsf q_*$ vanishes for
$i<j$ and is equal to $\int\chi\,(\mathsf n\cdot\zeta_1)^j\,dx/|\dot x|\ne0$ for $i=j$, and
the matrix
in \eqref{eq:wc-rank} is triangular with nonzero diagonal entries.
\end{proof}

As in Section~\ref{ss:corr-rank}, the derivative of the three quantities
$(g,\partial_{\mathsf q}g,\partial_{\mathsf q}^2g)$ at $\theta=0$ in the direction of a
function $U$ is a linear map of $C^{32}(\T^{l+1})$ to $\R^3$ whose norm is bounded uniformly on
the chart and which depends continuously on the point of the chart; so the determinant
\eqref{eq:wc-rank} does not vanish for functions close to the $W_j$ in $C^{32}$ and for points
of the chart close to the given one.

\subsection{The choice of the correction}\label{ss:wc-choice}

\begin{proposition}[the correction]\label{prop:wc-correction}
For $\eta$ and $e_{\mathrm{cut}}$ as in Section~\textup{\ref{ss:wc-setting}} there are a
finite set\/ $\mathsf S_\Psi\subset\Z^{l+1}$ and, for every finite set\/
$\mathsf S\supset\mathsf S_\Psi$, a number $\varrho_{\mathsf S}>0$ such that for almost
every\/ $\Psi\in\mathfrak T_{\mathsf S}$ with coefficients less than $\varrho_{\mathsf S}$ in
absolute value, for the Hamiltonian\/ $\mathsf H_0+\Psi$ and both signs $\sigma$, no chart
of Lemma~\textup{\ref{lem:wc-charts}} has an $M$-point or an inner $M$-point. Consequently
every cycle of the families has a homoclinic orbit which is transverse in the level, and,
if all the signs are $-1$, there are levels $\mathcal E',\mathcal E''$ in
$(\mathcal E_t,\mathcal E_P)$ with a connection from the cycle of the inner family to the
cycle of the outer family on the level $\mathcal E'$, and a connection in the opposite
direction on the level $\mathcal E''$, both transverse in the level.
\end{proposition}

\begin{proof}
\emph{Reduction to window charts.} Let $\mathfrak Z$ be the set of the $M$-points of the
window charts of the list and $\mathfrak Z_{\mathrm{in}}$ the set of the inner $M$-points of
the inner charts, for $\theta=0$; both are compact. Consider a point of
$\mathfrak Z_{\mathrm{in}}$. By Lemma~\ref{lem:wc-charts}(c) the traces of the two manifolds
on the section have at the corresponding point exactly one common tangent line. By
Lemma~\ref{lem:canonical} there is a canonical window at this point whose first axis is
this line; in it the two traces are graphs with the properties required of a window chart,
on a small set\/ $\mathsf B$ and for the levels and the parameters close to the given ones,
because the tangent spaces of the two traces at the point have the form of
Lemma~\ref{lem:canonical}. Here the traces are the images of parts of the local manifolds
of the fixed points of the return maps under numbers of iterations which are bounded for
the fixed $\eta$. Hence they are of class $C^3$ in all the variables, and if\/ $\mathsf B$
is small, the past half-orbits of the points of the unstable trace and the future
half-orbits of the points of the stable one are uniformly close to those of the given
point. The union of the orbit of the given point and of the two cycles is compact, and on
it the property of Lemma~\ref{lem:wc-charts}(d) holds with a margin; so this property
holds for the new chart as well. This is a window chart, and by Lemma~\ref{lem:inner-full},
applied to the curves of Lemma~\ref{lem:wc-charts}(c), the given point is an $M$-point of
it. The same is true for all the inner $M$-points with $(\mathsf q,\mathcal E,\theta)$ in a
neighbourhood of the given point: the hypotheses of Lemma~\ref{lem:inner-full} are open
conditions in the fixed window. We choose a finite cover of $\mathfrak Z_{\mathrm{in}}$ by
such neighbourhoods and add the corresponding window charts to the list; let
$\mathfrak Z'$ be the compact set of the $M$-points at $\theta=0$ of all the window charts
of the extended list, taken on closed smaller sets.

\emph{The assumptions \ref{V1}, \ref{V2}.} The orbit of a point of $\mathfrak Z'$ is not
periodic: it is asymptotic to two different cycles, or it passes through a window which
does not contain the points of the cycle. The condition \ref{V2} holds by
Lemma~\ref{lem:wc-charts}(d): for\/ $\mathsf X=\T$ the orbit makes full turns in the past,
and the function $\mathcal E-U_\eta$ cannot vanish identically on a full turn, because then
$V$ would differ from $\mathcal E$ by at most $l\eta$ on the whole circle, while the
oscillation of $V$ is greater than $2l\eta_0$; so on each turn there is an interval of the
circle over which this function does not vanish. For the
long rotations $\mathsf X$ is the strip\/ $\mathsf X_{\mathrm o}$ of
Proposition~\ref{prop:wl-facts}(b), and along the orbits which consist of links the kinetic
energy, which is equal to $\mathcal E-U_\eta$ for\/ $\Psi=0$, is at least $c_{\mathrm o}>0$ on
$\mathsf X_{\mathrm o}$ by that proposition; so $\mathcal E-U_\eta\ne0$ on the passages of the
orbit over\/ $\mathsf X$.

\emph{The finite list and the count of dimensions.} By Lemma~\ref{lem:wc-rank} and the
remark after it, every point of $\mathfrak Z'$ has three functions and a neighbourhood in
its chart on which the determinant \eqref{eq:wc-rank} does not vanish. We choose a finite
subcover, replace the functions by trigonometric polynomials which are close to them in
$C^{32}$, and let\/ $\mathsf S_\Psi$ be the union of their spectra. For a finite\/
$\mathsf S\supset\mathsf S_\Psi$ and the family of corrections defined by
$\mathfrak T_{\mathsf S}$, with $\theta\in\R^m$, the matrix of the derivatives of
$(g,\partial_{\mathsf q}g,\partial_{\mathsf q}^2g)$ with respect to $\theta$ has the rank
three on each of the closed neighbourhoods at $\theta=0$. For this family the functions $g$
are of class $C^3$ in $(\mathsf q,\mathcal E,\theta)$, so these derivatives are continuous,
and the rank is three for\/ $|\theta|\le\varrho$ with some $\varrho>0$, which depends on\/
$\mathsf S$. Hence the $M$-points
in the product of an open neighbourhood and of the ball $\{|\theta|<\varrho\}$ form a
submanifold of class $C^1$ and of dimension $m-1$ of a space of dimension $m+2$, and its
projection to the space of $\theta$ has measure zero. For a small $\varrho$ and\/
$|\theta|<\varrho$ every $M$-point of a window chart of the list lies in one of the open
neighbourhoods, and every inner $M$-point lies in one of the neighbourhoods of the first
step, where it gives an $M$-point of a window chart; otherwise a sequence of such points
with $\theta_n\to0$ would have a limit point in $\mathfrak Z$ or in
$\mathfrak Z_{\mathrm{in}}$ outside the covers. Therefore for\/ $|\theta|<\varrho$ outside a
set of measure zero no chart has an $M$-point or an inner $M$-point.

\emph{The consequences.} By Lemma~\ref{lem:wc-charts}(a), (c) every cycle of the families
has a simple zero in one of its charts, hence a homoclinic orbit transverse in the level.
In a chart of the turn the equation $g_{\mathrm{in}}=0$ defines a function
$\mathcal E=\mathsf L(\mathsf q)$, and at a point with\/ $\mathsf L'=0$ we have
$\partial_{\mathsf q}g_{\mathrm{in}}=0$ and therefore
$\partial_{\mathsf q}^2g_{\mathrm{in}}\ne0$, $\mathsf L''\ne0$. Thus there is a point with\/
$\mathsf L'\ne0$, which is a simple zero on its level, and Lemma~\ref{lem:wc-charts}(c)
gives the transversality in the level.
\end{proof}

Remark~\ref{rem:correction} applies to this proposition as well.

\subsection{Proof of Theorem~\ref{thm:wall}}\label{ss:wc-proof}
The numbers $\tau_w$ and $\epsilon_w$ are those of Section~\ref{ss:wc-setting}. Let
$\eta_0$ be as there, $\eta\in(0,\eta_0]$, $e_0=e_1$, $e_{\mathrm{cut}}\ge e_0$, and let\/
$\mathsf S_\Psi$ be the set of Proposition~\ref{prop:wc-correction}. By the convention stated
after Theorem~\ref{thm:wall}, the real trigonometric polynomials with the spectrum in\/
$\mathsf S_\Psi$ form the space\/ $\mathfrak T_{\mathsf S_\Psi}$. As in
Section~\ref{ss:corr-setting}, a basis of this space, normalized so that its elements have
norms at most one in $C^{32}$, defines a family of corrections, in which $\theta$ is the vector
of the coefficients of\/ $\Psi$ up to constant factors, and\/ $|\theta|$ is at most a constant
depending on\/ $\mathsf S_\Psi$ times the largest coefficient. Let $\varrho_\Psi$ be so small
that\/ $|\theta|\le\varrho_2$ for the polynomials with coefficients less than $\varrho_\Psi$ and
that the proposition applies. For almost every\/
$\Psi\in\mathfrak T_{\mathsf S_\Psi}$ with coefficients less than $\varrho_\Psi$ the
conclusions of Proposition~\ref{prop:wc-correction} hold, and we take the continued
families of Lemma~\ref{lem:wc-cycles}.

(i) The properties of the cycles, including the absence of multipliers which are negative
real numbers, and the twist are given by Lemma~\ref{lem:wc-cycles}, and the transverse
homoclinic orbits by Proposition~\ref{prop:wc-correction}. If all the signs are $-1$, then
$\mathcal E_t<\mathcal E_P<0$ by the choice of $\eta_0$ in Section~\ref{ss:wc-setting}.

(ii) The two connections are given by Proposition~\ref{prop:wc-correction}.

(iii) The cycles $P^\sigma$ and $C_s^\sigma$, the connections between them, the saddle family
and the estimates \eqref{eq:wall-saddle-end} for\/ $\Psi=0$ are given by
Proposition~\ref{prop:wl-summary}, and the absence of multipliers which are negative real
numbers by Lemma~\ref{lem:wc-multipliers}; they continue by Lemma~\ref{lem:wc-cycles}, the
saddle family over the interval\/ $\mathcal I_C$, and the estimates, which hold with a margin,
persist for small $\varrho_\Psi$.

(iv) For\/ $\Psi=0$ the cycle of the level $\mathcal E_{\mathrm{cut}}$ is
$\gamma^\sigma(e_{\mathrm{cut}})$, and by Proposition~\ref{prop:wall-rotations}(c) and
Proposition~\ref{prop:wall-far}(c), in which $z_c$ is within $c_1/e_{\mathrm{cut}}$ of
$z_s$ for\/ $\Psi=0$, the estimates \eqref{eq:wall-far-end} hold with a constant depending
on the data; doubling the constant we get strict inequalities, which persist.

If\/ $\mathsf S_\Psi$ is replaced by a larger finite set $\mathsf S$, the same argument
applies with the number $\varrho_{\mathsf S}$ of
Proposition~\ref{prop:wc-correction}. \qed

\begin{remark}[several nodes]\label{rem:wc-nodes}
In the applications the corrections of the models of different nodes are parts of one
perturbation of the original system, and the node of a model is a point of the space of
the actions. The corrections chosen for the different nodes are combined by an
interpolation in the actions, which changes neither the values of the perturbation at the
nodes nor, therefore, the models; this is done in Part~V, where the perturbation is
designed. For the models it is only essential that the admissible corrections of each node
form a set of full measure in a ball of a finite-dimensional space of trigonometric
polynomials, which may be enlarged, and that the radius of the ball is chosen after the
strengths and the cuts of all the nodes.
\end{remark}

\part{The choice of the perturbation}\label{part:prep}

\section{The choice of the perturbation: setting and tools}\label{sec:prep}

In Parts~III and~IV the perturbation was a given function, written as a sum of a few
harmonics which form the models at the nodes and on the edges, and of an error. In this part
we show that such perturbations fill a sector around a suitable direction of the space
$\cA_\sigma$, and that the direction can be found in every open set of directions: for
every nonempty open subset $O'$ of the unit sphere there are a function $B_*\in\cA_\sigma$
with $B_*/\|B_*\|\in O'$ and two routes such that for all the perturbations $F=aw$ with $w$
close to $B_*/\|B_*\|$ and with a small amplitude $a>0$, and for all the energies close to
the reference energy, the system defined by $H+F$ has along both routes the normal forms of
Part~III with the models of Part~IV. The precise statements are
Theorem~\ref{thm:prep-three} for $n=3$ and Theorem~\ref{thm:prep-higher} for $n\ge4$. They
give the part of condition~\ref{C1} which does not concern the folds; the dynamical
consequences are drawn in Parts~VI and~VII.

There are three difficulties. First, the perturbation must be analytic on the whole complex
neighbourhood $\Ks$, so it cannot be localized near the routes: what is prescribed at one
place is present everywhere. Secondly, the accuracy with which a model must be realized at
a node becomes known only after the model itself has been chosen, and the model contains
small parameters which are chosen late. Thirdly, the same function must serve two routes
and all the energies of an interval which does not shrink when the amplitude tends to
zero. Accordingly three norms are used, and they play different roles. The norm of\/
$\cA_\sigma$ only keeps the direction of the perturbation in the given open set. The norms
of $C^k$ on the real domain, which are controlled by the norm of\/ $\cA_\sigma$, measure
the errors of the normal forms on the edges; these errors need not be small compared with
the small parameters of the models. Finally, at the nodes the models are realized exactly at
the centre, by an interpolation in the actions, and the error of the normal form there is
of the order of the unit of action, however small the parameters of the model are.

Throughout the part we fix $H\in\fH$, a number $\sigma>0$, an admissible pair
$L=(D_1,D_2)\in\cL(H)$, a reference energy $E_*$ for it
\textup{(}Definition~\ref{def:reference}\textup{)}, and a nonempty open set
$O'\subset\Sph(\cA_\sigma)$. We write $X=\cA_\sigma$, and $\nu$, $\cQ$, $\Gamma_\Pi$ etc.\
have the meaning of Part~II.

\subsection{Representatives and sectors}\label{ss:prep-sectors}
A \emph{representative} is a function $B_*\in X\setminus\{0\}$; its \emph{direction} is
$w_*=B_*/\|B_*\|$. For a perturbation $F=a\,w$ with $a>0$ and\/ $\|w\|=1$ we put
\begin{equation}\label{eq:prep-lambda}
 \lambda=\frac a{\|B_*\|},\qquad B=\|B_*\|\,w,\qquad\text{so that}\quad F=\lambda\,B,\qquad
 B-B_*=\|B_*\|\,(w-w_*) .
\end{equation}
Thus $\lambda$ is the size of the perturbation measured by the representative, and by
\eqref{eq:real-norms}
\begin{equation}\label{eq:prep-real}
 \|B-B_*\|_{C^k(\T^n\times\overline D)}\le C_{k,\sigma}\,\|B_*\|\,\|w-w_*\| .
\end{equation}
The normal forms of Part~III are applied with $B_*$ as the reference perturbation; the
estimates then hold on the sector $\Sect(O,\bar a)$ for a small neighbourhood $O$ of $w_*$
and a small $\bar a$ \textup{(}Remark~\ref{rem:node-comments}(4)\textup{)}.

The constructions below consist of long chains of choices, and the order of the choices is
essential. We use the following convention. The statement that a number $x$ \emph{can be
taken arbitrarily small after} certain objects $\mathfrak o$ means that there is a positive
number $\bar x$, depending only on $\mathfrak o$ and on the objects fixed above, such that
all the assertions which follow hold for every $x\in(0,\bar x]$; similarly for
``arbitrarily large'', for a neighbourhood which can be taken arbitrarily small, and for a
choice which is possible outside a set of measure zero. In particular, any further condition
of the form $x\le\bar x'(\mathfrak o)$ with a positive function $\bar x'$ can be added to
such a choice. In Parts~VI, VII and~VIII conditions of this kind will be added at several
steps; therefore we state for each step what the preceding objects are.

\subsection{Trigonometric polynomials}\label{ss:prep-trig}
Let
\[
 \mathfrak D_\sigma=\{p\in\C^n:\ \dist(p,\overline D)\le\sigma\},
\]
and let $\cA^0_\sigma$ be the space of the continuous functions on\/ $\mathfrak D_\sigma$
which are holomorphic in its interior. A \emph{trigonometric polynomial} is a function of the form
\[
 F(\theta,p)=\sum_{k\in\mathsf S}\widehat F(k,p)\,e^{2\pi ik\cdot\theta},\qquad
 \widehat F(k,\cdot)\in\cA^0_\sigma ,
\]
with a finite set\/ $\mathsf S\subset\Z^n$. It is real at the real points, and so belongs to
$\cA_\sigma$, if and only if $\widehat F(-k,p)=\overline{\widehat F(k,\bar p)}$; we then call
it a real trigonometric polynomial. The set of the vectors $k$ with
$\widehat F(k,\cdot)\not\equiv0$ is the \emph{spectrum} of $F$. For
$c\in\cA^0_\sigma$ the supremum of the function $|c(p)\,e^{2\pi ik\cdot\theta}|$ on $\Ks$
is at most $e^{2\pi\sigma|k|_1}\sup|c|$, where $|k|_1=\sum|k_i|$; hence the norm of a real
trigonometric polynomial $F$ in $\cA_\sigma$ is at most
$\sum_ke^{2\pi\sigma|k|_1}\sup|\widehat F(k,\cdot)|$.

\begin{lemma}[Fej\'er means]\label{lem:fejer}
The trigonometric polynomials are dense in $\cA_\sigma$. Consequently every nonempty open
subset of\/ $\Sph(\cA_\sigma)$ contains the direction of a real trigonometric polynomial.
\end{lemma}

\begin{proof}
Let $k_N(x)=\sum_{|j|<N}(1-|j|/N)\,e^{2\pi ijx}$ be the Fej\'er kernel on $\T$; it is
nonnegative, its integral is one, and for every $\delta>0$ its integral over the set
$\{|x|\ge\delta\}$ tends to zero as $N\to\infty$. For $F\in\cA_\sigma$ let
\[
 (\Phi_NF)(\theta,p)=\int_{\T^n}F(\theta+s,p)\,\prod_{i=1}^nk_N(s_i)\,ds .
\]
The real translations of the angles map $\Ks$ onto itself, so they act on $\cA_\sigma$ by
isometries, and the map $s\mapsto F(\cdot+s,\cdot)$ is continuous in the norm, because $F$ is
uniformly continuous on the compact set $\Ks$. Hence $\Phi_NF\in\cA_\sigma$, it is real at
the real points, and
\[
 \|\Phi_NF-F\|\le\int_{\T^n}\|F(\cdot+s,\cdot)-F\|\,\prod_ik_N(s_i)\,ds\longrightarrow0 .
\]
For real $\theta$ we have
\[
 \Phi_NF=\sum_{|k_i|<N}\ \prod_i\Bigl(1-\frac{|k_i|}N\Bigr)\,\widehat F(k,p)\,
 e^{2\pi ik\cdot\theta},\qquad
 \widehat F(k,p)=\int_{\T^n}F(\theta,p)\,e^{-2\pi ik\cdot\theta}\,d\theta ,
\]
where $\widehat F(k,\cdot)$ belongs to $\cA^0_\sigma$; both sides are holomorphic in $\theta$
in the strip, so the equality holds on $\Ks$.
\end{proof}

No approximation by polynomials in the actions is needed here: the coefficients of the
trigonometric polynomials are arbitrary elements of $\cA^0_\sigma$.

\subsection{Old rows and old averages}\label{ss:prep-old}
Let $V_0$ be a real trigonometric polynomial in $\cA_\sigma$ with the spectrum\/
$\mathsf S_0$. Its \emph{old rows} are the primitive vectors $k\in\Z^n$ such that
$jk\in\mathsf S_0$ for some integer $j\ge1$; from each pair $\pm k$ we take one vector, and
we denote the set of the old rows by $\cK(V_0)$. This is a finite set of primitive vectors, no
two of which are proportional, as in Section~\ref{ss:routes-notation}, and every nonzero
vector of\/ $\mathsf S_0$ is a multiple of exactly one old row. For $k\in\cK(V_0)$ and a
real point $p$ the \emph{old average} is the real trigonometric polynomial of one variable
\begin{equation}\label{eq:old-average}
 \overline V_k(\phi;p)=\sum_{j\in\Z\setminus\{0\}}\widehat V_0(jk,p)\,e^{2\pi ij\phi},
 \qquad\phi\in\T .
\end{equation}
If $p$ lies on the old wall $W_k$ and on no other old wall, the harmonics of $V_0$ which
are resonant at $p$ are exactly those of\/ $\overline V_k(k\cdot\theta;p)$ and the
constant term. Hence at an old-wall node of a route the function \eqref{eq:old-average},
divided by the speed of the clock, is the potential of the senior angle in the model
\eqref{eq:node-model}.

A real function $f$ of class $C^2$ on $\T$ satisfies the \emph{extremal condition} if it has
exactly one point of absolute maximum and exactly one point of absolute minimum, and
$f''\ne0$ at both. This condition is open in $C^2$. Both extrema are required because the old
average enters the model at an old-wall node with the sign of\/ $\cQ_p(k,k)$; this sign is
constant on each pad, but it need not be the same on all the pads of the row $k$, so that the
maximum is used on some pads and the minimum on others.

\begin{lemma}\label{lem:extrema}
Let $f$ be a real function of class $C^3$ on $\T$. For almost every $(a,b)\in\R^2$ the
function $f(\phi)+a\cos(2\pi\phi)+b\sin(2\pi\phi)$ satisfies the extremal condition.
\end{lemma}

\begin{proof}
Let $f_{a,b}$ be this function and $\mathsf M(a,b)=\max f_{a,b}$. The function\/ $\mathsf M$
is convex, as a maximum of affine functions of $(a,b)$, hence differentiable almost
everywhere. If $f_{a,b}$ attains its maximum at two different points $\phi_1,\phi_2$, then
the affine functions
$\mathsf M(a,b)+(a'-a)\cos(2\pi\phi_i)+(b'-b)\sin(2\pi\phi_i)$ of $(a',b')$ are two different
lower bounds for\/ $\mathsf M$ which are exact at $(a,b)$, so\/ $\mathsf M$ is not
differentiable at this point. Thus the point of maximum is unique for almost every $(a,b)$,
and the same holds for the minimum. Further, the function
$\mathsf g(\phi,a,b)=f_{a,b}'(\phi)$ has a nonzero derivative with respect to $(a,b)$ at
every point, so its zero set is a surface of class $C^2$ in $\T\times\R^2$. By the theorem
of Sard almost every $(a,b)$ is a regular value of the projection of this surface to
$\R^2$, and at a point of the surface over a regular value
$\partial_\phi\mathsf g\ne0$. Hence for almost every $(a,b)$ all the critical points of
$f_{a,b}$ are nondegenerate.
\end{proof}

\subsection{Interpolation in the actions}\label{ss:prep-interpolation}
Let $p_1,\dots,p_N$ be different points of\/ $\R^n$. The polynomials
\begin{equation}\label{eq:prep-ell}
 \ell_i(p)=\prod_{j\ne i}\frac{(p-p_j)\cdot(p_i-p_j)}{|p_i-p_j|^2}\qquad(1\le i\le N)
\end{equation}
satisfy $\ell_i(p_j)=\delta_{ij}$; for $N=1$ we put $\ell_1=1$. They are bounded on\/
$\mathfrak D_\sigma$. If $f_1,\dots,f_N$ are real trigonometric polynomials on $\T^n$ with
constant coefficients, then $\sum_i\ell_i(p)f_i(\theta)$ is a real trigonometric polynomial
in $\cA_\sigma$, because the polynomials $\ell_i$ have real coefficients, and it is equal to
$f_i$ on the torus over $p_i$, and
\begin{equation}\label{eq:prep-interp-norm}
 \Bigl\|\sum_i\ell_i\,f_i\Bigr\|\le C\,\max_i\,\max_k|\widehat f_i(k)| ,
\end{equation}
where $C$ depends on the points, on $\sigma$, on the domain and on a finite set which
contains the spectra of the functions $f_i$.

\begin{lemma}[old averages at marked points]\label{lem:old-extrema}
Let $V_0$ be a real trigonometric polynomial in $\cA_\sigma$, and for every old row
$k\in\cK(V_0)$ let a finite set\/ $\mathfrak M_k\subset D$ be given. For every
$\epsilon>0$ there is a real trigonometric polynomial $V_0'\in\cA_\sigma$ with\/
$\|V_0'-V_0\|<\epsilon$ and $\cK(V_0')=\cK(V_0)$ such that for every $k$ and every
$p\in\mathfrak M_k$ the old average $\overline V{}'_k(\cdot\,;p)$ of $V_0'$ satisfies the
extremal condition. The same then holds for all the points $p$ of a neighbourhood of\/
$\mathfrak M_k$.
\end{lemma}

\begin{proof}
For each $k$ let $\ell^k_p$, $p\in\mathfrak M_k$, be the polynomials \eqref{eq:prep-ell} of
the set\/ $\mathfrak M_k$, and let
\[
 V_0'=V_0+\sum_{k\in\cK(V_0)}\ \sum_{p\in\mathfrak M_k}\ell^k_p\,
 \bigl(a_{k,p}\cos(2\pi k\cdot\theta)+b_{k,p}\sin(2\pi k\cdot\theta)\bigr).
\]
The added harmonics are $\pm k$ with $k\in\cK(V_0)$, so no new old rows appear, and the
old average of the row $k$ at a point $p\in\mathfrak M_k$ becomes
$\overline V_k(\phi;p)+a_{k,p}\cos2\pi\phi+b_{k,p}\sin2\pi\phi$. By Lemma~\ref{lem:extrema}
the numbers $a_{k,p},b_{k,p}$ can be chosen arbitrarily small so that the extremal condition
holds; we choose them, in addition, so that the coefficients of the harmonics $\pm k$ of
$V_0'$ do not vanish identically, which excludes one more set of measure zero. Then no old
row disappears, and by \eqref{eq:prep-interp-norm} the norm of the correction is small. The last
assertion holds because the old average depends continuously on $p$ in $C^2$.
\end{proof}

The second use of the interpolation is the following. A function which is prescribed along
the routes is only smooth, and it has to be replaced by an analytic one. At a node the
model of Theorem~\ref{thm:fullnode} depends on the reference perturbation only through its
values on the torus over the node, and the error of the normal form tends to zero with
$\lambda$, with\/ $|E-E_*|$ and with the distance from the perturbation to the reference
one; the constant in this estimate depends on a norm of the reference perturbation, but it
is fixed before these quantities are chosen. Therefore it suffices to approximate the
prescribed function in a real norm of finite order, with an accuracy which is known in
advance, provided that the approximation is exact on the tori over the nodes.

\begin{lemma}[two accuracies]\label{lem:two-accuracies}
Let
\[
 V_1(\theta,p)=\sum_{k\in\mathsf S}v_k(p)\,e^{2\pi ik\cdot\theta}
\]
be a real function, where\/ $\mathsf S\subset\Z^n$ is finite and the functions $v_k$ are of
class $C^\infty$ on $\R^n$ with compact supports. Let $p_1,\dots,p_N\in\overline D$ be
different points, $k_0\ge0$ an integer and $\delta>0$. There is a real trigonometric
polynomial
\[
 V_2(\theta,p)=\sum_{k\in\mathsf S}\tilde v_k(p)\,e^{2\pi ik\cdot\theta}
\]
whose coefficients $\tilde v_k$ are polynomials in $p$, such that
\[
 \|V_2-V_1\|_{C^{k_0}(\T^n\times\overline D)}<\delta,\qquad
 V_2(\theta,p_i)=V_1(\theta,p_i)\quad\text{for all }\theta\in\T^n,\ 1\le i\le N .
\]
In particular $V_2\in\cA_\sigma$, and its norm in $\cA_\sigma$ is finite, although it is
not controlled by $\delta$.
\end{lemma}

\begin{proof}
The polynomials are dense in $C^{k_0}$ on the compact set $\overline D$: the convolution of
$v_k$ with a narrow Gaussian kernel is an entire function which is close to $v_k$ with its
derivatives, and it is approximated with its derivatives on a ball by its Taylor
polynomials. Let $P_k$ be polynomials with $P_{-k}=\overline{P_k}$ on $\R^n$ and with\/
$\|P_k-v_k\|_{C^{k_0}(\overline D)}\le\delta'$, and put
\[
 \tilde v_k=P_k+\sum_{i=1}^N\ell_i\,\bigl(v_k(p_i)-P_k(p_i)\bigr).
\]
Then $\tilde v_k(p_i)=v_k(p_i)$, the reality condition holds, and\/
$\|\tilde v_k-v_k\|_{C^{k_0}(\overline D)}\le
(1+\sum_i\|\ell_i\|_{C^{k_0}(\overline D)})\,\delta'$. The derivatives with respect to the
angles multiply the harmonics by constants which depend on\/ $\mathsf S$ only. Hence the
required inequality holds if $\delta'$ is small enough.
\end{proof}

\subsection{Cancellation at foreign resonances}\label{ss:prep-cancel}
For $n=3$ a harmonic which is prescribed along one edge may be resonant at isolated points
of other edges. There it cannot be removed, and it is made small by the vanishing of its
coefficient.

\begin{lemma}[cancellation polynomials]\label{lem:cancellation}
Let\/ $\mathsf C\subset\R^n$ be compact, let $s:\mathsf C\to\{1,-1\}$ be continuous, and
let\/ $\mathsf F\subset\R^n\setminus\mathsf C$ be finite. There is a real polynomial $P$ on
$\R^n$ such that
\[
 |P-s|<\tfrac12\ \text{ on }\mathsf C,\qquad
 \partial^\beta P(z)=0\ \text{ for }z\in\mathsf F,\ |\beta|\le3 .
\]
\end{lemma}

\begin{proof}
Let $Q(p)=\prod_{z\in\mathsf F}|p-z|^4$, where $|p-z|^2=\sum_\nu(p_\nu-z_\nu)^2$; for
$\mathsf F=\varnothing$ we put $Q=1$. This is a polynomial which is positive on $\mathsf C$
and vanishes at every point of\/ $\mathsf F$ together with its derivatives of orders at most
three. By the theorem of Weierstrass there is a polynomial $P_0$ with\/
$|P_0-s/Q|<(2\max_{\mathsf C}Q)^{-1}$ on $\mathsf C$, and $P=Q\,P_0$ has the required
properties.
\end{proof}

A coefficient with such a zero is small near the zero in the norms which are relevant in an
edge chart, where every derivative with respect to a rescaled action carries the factor $d$:
if $c$ is a $C^\infty$ function on the closed unit ball around $z$ which vanishes at $z$
with its derivatives of orders at most three, for instance a polynomial, then for every $r$
there is $C_r$ such that for $0<d\le1$ and\/ $|p-z|\le1$
\begin{equation}\label{eq:prep-zero}
 \sum_{|\beta|\le r}d^{|\beta|}\,|\partial^\beta c(p)|\le C_r\,\bigl(|p-z|+d\bigr)^4 .
\end{equation}
Indeed, $|\partial^\beta c(p)|\le C|p-z|^{4-|\beta|}$ for\/ $|\beta|\le4$, and the
derivatives of higher orders are bounded. Harmonics which are left in the Hamiltonian of an
edge chart are estimated in this way; see Remark~\ref{rem:edge-field}(5).

\section{Three degrees of freedom}\label{sec:prep-three}

Let $n=3$. Then $m=2$, an edge has one strong pair, and every node is a full node with two
active pairs, to which the model of two active angles applies directly. The perturbation is
built from the harmonics of the old part, from one new harmonic for each rational line of
the routes, and from a small correction which realizes the corrections of the models. The
strengths of the new harmonics are different and are chosen one after another, from the
senior rows to the junior ones.

\subsection{The statement}\label{ss:three-statement}
We use the notation of Theorem~\ref{thm:routes}: the routes\/ $\mathfrak r^1,\mathfrak r^2$,
the set $\cK_{\mathrm{new}}$ of the rows of their segments, the seniority, the arcs
$\hat\seg$, and the sets $C_\kappa$ and $F_\kappa$. For $\kappa\in\cK_{\mathrm{new}}$ and
$x\in C_\kappa$ let
\[
 s_\kappa(x)=\sign\cQ_x(\kappa,\kappa) ;
\]
this function is continuous on $C_\kappa$, because the plane of $\kappa$ is nondegenerate at
the points of the edge segments.

\begin{theorem}[preparation for $n=3$]\label{thm:prep-three}
Let $n=3$. The following objects can be chosen one after another.
\begin{enumerate}[label=\textup{(\Roman*$_3$)},leftmargin=*]
\item\label{I3} \emph{The old part.} A real trigonometric polynomial $V_0\in X$ and a number
$\Delta_O\in(0,\frac12\|V_0\|)$ such that $B/\|B\|\in O'$ for every $B\in X$ with\/
$\|B-V_0\|<\Delta_O$; the set $\cK=\cK(V_0)$ of its old rows; the sets $U^\varrho$ and the pads
$(\cN^\varrho_i,M^\varrho_i,Y^\varrho_i)$ of Theorem~\textup{\ref{thm:routes}} for $H$, $L$,
$E_*$ and $\cK$; and nonempty open sets $Y'^\varrho_i\subset Y^\varrho_i$ such that the old
average of the row $k^\varrho_i$ satisfies the extremal condition at the points of the wall
$W_{k^\varrho_i}\cap\cN^\varrho_i$ with $y\in Y'^\varrho_i$.
\item\label{II3} \emph{The routes.} Routes $\mathfrak r^1$, $\mathfrak r^2$ with the
properties \textup{(a)}--\textup{(d)} of Theorem~\textup{\ref{thm:routes}}, for the sets
$Y'^\varrho_i$ and for windows contained in $(-\frac18,\frac18)\setminus\{0\}$.
\item\label{III3} \emph{The cancellation polynomials.} For every
$\kappa\in\cK_{\mathrm{new}}$ a real polynomial $P_\kappa$ on $\R^3$ with
$s_\kappa P_\kappa>\frac12$ on $C_\kappa$ which vanishes at every point of $F_\kappa$
together with its derivatives of orders at most three.
\item\label{IV3} \emph{The strengths.} Numbers $t_\kappa\in(0,1]$,
$\kappa\in\cK_{\mathrm{new}}$, chosen in the order of decreasing seniority; each $t_\kappa$
can be taken arbitrarily small after \ref{I3}--\ref{III3}, the width $\rho_{\mathrm e}$ of the
edge charts described below and the strengths of the rows which are senior to $\kappa$. We
put
\begin{equation}\label{eq:three-P}
 \mathsf P=V_0+\sum_{\kappa\in\cK_{\mathrm{new}}}t_\kappa\,P_\kappa(p)\,
 \cos(2\pi\kappa\cdot\theta).
\end{equation}
\item\label{V3} \emph{The cuts.} For every node $a$ of the two routes a number $e_a>0$, which
can be taken arbitrarily large after \ref{I3}--\ref{IV3} and the auxiliary numbers described
below.
\item\label{VI3} \emph{The corrections.} For every node $a$ a real trigonometric polynomial\/
$\Psi_a$ on $\T^2$. Its spectrum is a finite set\/ $\mathsf S_a$, which can be taken
arbitrarily large after \ref{I3}--\ref{V3}; its coefficients can be taken arbitrarily
small after this, and outside a set of measure zero in the space of the coefficients. We put
\begin{equation}\label{eq:three-W}
 \mathsf W=\sum_a\ell_a(p)\,\sigma_a\,\Psi_a\bigl(h_a\cdot\theta-\phi_a,\ l_a\cdot\theta\bigr),
 \qquad B_*=\mathsf P+\mathsf W ,
\end{equation}
where the sum is taken over the nodes, $\ell_a$ are the polynomials \eqref{eq:prep-ell} of
the set of the nodes, and $h_a$, $l_a$, $\sigma_a$, $\phi_a$ are defined in
Section~\textup{\ref{ss:three-nodes}}.
\item\label{VII3} \emph{The sector.} A neighbourhood $O\subset O'$ of the direction
$w_*=B_*/\|B_*\|$, an interval $\cI\ni E_*$ and a number $\bar a>0$, which can be taken
arbitrarily small after \ref{I3}--\ref{VI3}.
\end{enumerate}
The normal forms involve auxiliary numbers: an integer $r\ge0$, the order of the estimates,
which is fixed in advance; a number $\rho_{\mathrm e}>0$, the width of the edge charts, which
can be taken arbitrarily large after \ref{I3}--\ref{III3} and is fixed before the strengths;
a radius $\rho_F>0$, which can be taken arbitrarily small after \ref{I3}--\ref{IV3} and
$\rho_{\mathrm e}$; and a number $M_0\ge1$, which can be taken arbitrarily large after
\ref{I3}--\ref{IV3} and $\rho_{\mathrm e}$. The steps \ref{V3}--\ref{VII3} are made after
these numbers, and the cuts satisfy \eqref{eq:three-cut-far}. The width of the node charts,
that is, the number $\rho$ of Proposition~\textup{\ref{prop:three-node}(d)}, is a different
number: it is chosen after \ref{VI3}, so that the node charts contain the cycles of the
models up to the cuts, and it enters only the threshold $\lambda_0$ in \ref{VII3}.
For every such choice\/ $\|B_*-V_0\|<\Delta_O$, and for every $F\in\Sect(O,\bar a)$ and
$E\in\cI$ the system defined by $H+F$ on the level $E$ has the normal forms described in
Proposition~\textup{\ref{prop:three-node}} at the nodes and in
Proposition~\textup{\ref{prop:three-edges}} on the edges, and the two descriptions are
related at the cuts as in Proposition~\textup{\ref{prop:three-cuts}}.
\end{theorem}

\input{figures/fig-order-three}

The theorem is proved in the rest of the section; the order of the choices is
shown in Figure~\ref{fig:order-three}. The wording ``can be taken arbitrarily
small after'' is that of Section~\ref{ss:prep-sectors}; thus the theorem asserts in
particular that none of the requirements imposed at a step restricts the choices of the
preceding steps. The conditions which are imposed in this section are: the bounds for the
norms, which keep the direction in $O'$; the a priori bound $t_\kappa\le1$ for the strengths;
the hypotheses of Theorem~\ref{thm:active} and the smallness of the corrections required by
Proposition~\ref{prop:ends} for the models at the nodes; and the condition on the norm of
the corrections and on the sector in Proposition~\ref{prop:three-edges}. The conditions
which are needed for the dynamics are added in Part~VI; they are of the same kind.

\subsection{The old part and the routes}\label{ss:three-old}
By Lemma~\ref{lem:fejer} there is a real trigonometric polynomial $V_0'$ with
$V_0'/\|V_0'\|\in O'$. Let $\cK=\cK(V_0')$. Theorem~\ref{thm:routes}, applied to $H$, $L$,
$E_*$ and $\cK$, gives the sets $U^\varrho$ and the pads; they do not depend on the
choices which follow. In every pad we choose a point of the wall, the \emph{mark}, and we
apply Lemma~\ref{lem:old-extrema} to $V_0'$ and to the sets of the marks of the pads of each
old row. For a small $\epsilon$ the polynomial $V_0$ which we obtain has its direction in
$O'$ and the same old rows, hence the same pads, and its old averages satisfy the extremal
condition at the marks and therefore on neighbourhoods of the marks in the walls; these
neighbourhoods define the sets $Y'^\varrho_i$. We fix $\Delta_O$ as in \ref{I3}, which is
possible because the map $B\mapsto B/\|B\|$ is continuous near $V_0$. This is step \ref{I3}.

For step \ref{II3} we apply the second part of Theorem~\ref{thm:routes} with the sets
$Y'^\varrho_i$, with the numbers $\mathsf G^\varrho_i=\pm1$ of the signs required in
Definition~\ref{def:tolerance}, with $\varepsilon=\frac14$, and with windows
$\cO^\varrho_i\subset(-\frac18,\frac18)\setminus\{0\}$. We obtain the routes, the seniority
and the arcs $\hat\seg$. Step \ref{III3} is Lemma~\ref{lem:cancellation}, applied to the
compact set $C_\kappa$, the function $s_\kappa$ and the finite set $F_\kappa$, which is
disjoint from $C_\kappa$ by its definition.

We recall the facts about the resonances which follow from the construction of
Section~\ref{ss:routes-three}.
\begin{enumerate}[label=\textup{(\roman*)},leftmargin=*]
\item A point of an arc $\hat\seg$ of a segment with the row $\kappa$ at which another row
$\kappa'\in\cK_{\mathrm{new}}$ is resonant is either a free turn which is an end point of the
segment, with the active rows $\kappa,\kappa'$, or a point of $F_{\kappa'}$.
\item An old row is resonant on the arcs $\hat\seg$ only at the old-wall nodes, and at an
old-wall node on the wall $W_k$ no old row other than $k$ and no new row other than the row
of its segment is resonant.
\item At a fold point of a segment with the row $\kappa$ only the multiples of $\kappa$ are
resonant.
\end{enumerate}
Indeed, in (i), if the point does not belong to $C_{\kappa'}$, it belongs to $F_{\kappa'}$
by the definition of this set; otherwise it lies on two arcs $\hat\seg$, $\hat\seg'$ with
different rows, and by Theorem~\ref{thm:routes}(d)(i) it is a free turn which is a common
end point of the two segments. Fact (ii) is Theorem~\ref{thm:routes}(d)(ii), and (iii) is
Theorem~\ref{thm:routes}(c). These properties of the arcs come from the construction of
Section~\ref{ss:routes-three}: the extensions $\hat\seg\setminus\seg$ are short arcs beyond
meetings which contain no meeting and no special point of a pinned segment, and the carriers
meet the old walls only at the special points of the pinned segments \textup{(}Steps~3
and~5 of that section\textup{)}.

The same holds on the levels $E$ close to $E_*$ for the continued arcs. For the new rows
this follows from Proposition~\ref{prop:continuation}(d) and from the fact that two
continued arcs with different rows meet only at a continued free turn: on the level $E_*$
two such arcs are disjoint or cross transversally at a free turn, and both properties
persist. For an old row $k$, on the level $E_*$ the
function $k\cdot g$ vanishes on the arcs only at the old-wall nodes of the wall $W_k$, where
the arc crosses the wall transversally \textup{(}Lemma~\ref{lem:datum}(b)\textup{)}; hence,
by the compactness of the arcs, on the nearby levels it vanishes only at the continued
nodes.

\subsection{The models at the nodes}\label{ss:three-nodes}
Let $a$ be a node of one of the routes, and $p_a$ the corresponding point of the level
$E_*$; the points $p_a$ are different. We denote by $h_a$ the senior and by $l_a$ the junior
of its two active rows: at a free turn these are the rows of the two segments which meet
there, and at an old-wall node $h_a$ is the old row and $l_a$ the row of the segment. Let
\begin{gather*}
 A_a=\cQ_{p_a}(h_a,h_a),\qquad b_a=\frac{\cQ_{p_a}(h_a,l_a)}{A_a},\qquad
 C_a=\cQ_{p_a}(l_a,l_a),\\
 D_a=C_a-A_ab_a^2 ,\qquad\sigma_a=\sign A_a .
\end{gather*}
By Theorem~\ref{thm:routes}(d) the node condition \eqref{eq:node} holds: $0<|b_a|<\frac18$
and $C_aD_a>0$. Let\/ $\Gamma_a$ be the resonance module of $p_a$, let $N_a$ be the index of
the lattice $\Z h_a\oplus\Z l_a$ in $\Gamma_a$, and let $\nu_a$ be the speed of the clock of
a node chart at $p_a$; by Lemma~\ref{lem:datum}(a) $N_a=1$ at an old-wall node. The
\emph{senior potential} of the node is the function of one angle
\[
 \mathcal V_a(\phi)=
 \begin{cases}
 t_{h_a}P_{h_a}(p_a)\cos(2\pi\phi)&\text{at a free turn},\\
 \overline V_{h_a}(\phi;p_a)&\text{at an old-wall node}.
 \end{cases}
\]
Let $\phi_a$ be the point of absolute maximum of $\sigma_a\mathcal V_a$. At a free turn
$\phi_a=0$, because $\sigma_a=s_{h_a}(p_a)$ and $s_{h_a}P_{h_a}>0$ on $C_{h_a}$; at an
old-wall node $\phi_a$ exists, is unique and nondegenerate by the extremal condition, the
node being a point of the wall with $y\in Y'$. We put
\begin{equation}\label{eq:three-model}
 V_a(x)=\sigma_a\,\bigl(\mathcal V_a(x+\phi_a)-\mathcal V_a(\phi_a)\bigr),\qquad
 \eta_a=t_{l_a}\,|P_{l_a}(p_a)|,
\end{equation}
and we denote by\/ $\mathsf H_a$ the model \eqref{eq:active-H} with
\[
 A=|A_a|,\qquad b=b_a,\qquad D=\sigma_aD_a,\qquad V=V_a,\qquad\eta=\eta_a,\qquad\Psi=\Psi_a .
\]

\begin{proposition}[the nodes]\label{prop:three-node}
Let the objects \ref{I3}--\ref{VI3} be chosen, and let $a$ be a node.
\begin{enumerate}[label=\textup{(\alph*)},leftmargin=*]
\item The data of\/ $\mathsf H_a$ satisfy \ref{A1}--\ref{A3}.
\item Let $M$ be a node chart at $p_a$ with the angles $x=(x_1,x_2)$, and let
$K_*(x,J)=\frac12J\cdot Q_*J+\bar V_*(x)$ be the model \eqref{eq:node-model} for the
reference perturbation $B_*$. Let $\alpha$ be the integer matrix whose rows are the
coordinates of $h_a$ and $l_a$ in the basis of\/ $\Gamma_a$ formed by the first two rows of
$M$, and let
\[
 (\phi,\zeta)=\alpha\,x-(\phi_a,0),\qquad J=\alpha^t\,(I_{\mathsf m},J_{\mathsf m}) .
\]
Then $J\cdot dx=I_{\mathsf m}\,d\phi+J_{\mathsf m}\,d\zeta$ and, up to an additive constant,
\begin{equation}\label{eq:three-node}
 K_*=\frac{\sigma_a}{\nu_a}\;\mathsf H_a\bigl(\phi,\zeta,I_{\mathsf m},J_{\mathsf m}\bigr).
\end{equation}
The map $x\mapsto(\phi,\zeta)$ identifies the torus of the angles $x$ with
$\R^2/\Lambda_a$, where $\Lambda_a=\alpha\,\Z^2$ is a lattice of index $N_a$ whose two
coordinate projections are $\Z$.
\item If\/ $\eta_a$ does not exceed the number $\eta_0$ of
Theorem~\textup{\ref{thm:active}} for the data $(|A_a|,b_a,\sigma_aD_a,V_a)$, the cut $e_a$
is at least the number $e_0$ of that theorem, and\/ $\Psi_a$ is one of the corrections
admitted there for $e_{\mathrm{cut}}=e_a$, with coefficients which are small enough for
Proposition~\textup{\ref{prop:ends}}, then the conclusions of
Theorem~\textup{\ref{thm:active}} hold for\/ $\mathsf H_a$, and those of
Propositions~\textup{\ref{prop:lift}} and~\textup{\ref{prop:ends}} for the Hamiltonian
\eqref{eq:three-node} on the covering.
\item For every $r\ge0$ and every width $\rho>0$ there are $C$ and $\lambda_0>0$, depending
on \ref{I3}--\ref{VI3}, $r$ and $\rho$, such that for $F=aw$ with
$\lambda=a/\|B_*\|\le\lambda_0$ and for
$E$ in the interval $\cI_*$ of the chart, the Hamiltonian $K$ of
Theorem~\textup{\ref{thm:fullnode}} for the system of $H+F$ on the level $E$ satisfies, for
$|J|\le\rho$,
\[
 \|K-K_*\|_{C^r}\le C\,\bigl(\sqrt\lambda+|E-E_*|+\|w-w_*\|\bigr).
\]
\end{enumerate}
\end{proposition}

\begin{proof}
(b) By Theorem~\ref{thm:fullnode}, $Q_*$ is the matrix of the form $\cQ_{p_a}/\nu_a$ in the
basis of\/ $\Gamma_a$, so
\[
 \tfrac12\,J\cdot Q_*J=\frac1{2\nu_a}\,\cQ_{p_a}\bigl(I_{\mathsf m}h_a+J_{\mathsf m}l_a\bigr)
 =\frac1{\nu_a}\Bigl(\tfrac{A_a}2\,(I_{\mathsf m}+b_aJ_{\mathsf m})^2
 +\tfrac{D_a}2\,J_{\mathsf m}^2\Bigr),
\]
which is $\sigma_a/\nu_a$ times the kinetic part of\/ $\mathsf H_a$. The potential
$\bar V_*$ is $1/\nu_a$ times the sum of the harmonics of $B_*$ which are resonant at
$p_a$, with their coefficients at $p_a$. By the facts (i), (ii) of
Section~\ref{ss:three-old} the resonant harmonics of\/ $\mathsf P$ are a constant, the
function $\mathcal V_a(h_a\cdot\theta)$ and the junior harmonic
$t_{l_a}P_{l_a}(p_a)\cos(2\pi l_a\cdot\theta)$; here we use that no nonzero vector of the
spectrum of $V_0$ is resonant at a free turn, that at an old-wall node the only such vectors are the
multiples of $h_a$, and that the new rows contribute only the harmonics $\pm\kappa$. Since
$\ell_b(p_a)=0$ for $b\ne a$ and $\ell_a(p_a)=1$, the function\/ $\mathsf W$ is equal to
$\sigma_a\Psi_a(h_a\cdot\theta-\phi_a,l_a\cdot\theta)$ on the torus over $p_a$, and all its
harmonics there belong to\/ $\Gamma_a$. Hence, up to a constant,
\begin{align*}
 \nu_a\,\bar V_*&=\mathcal V_a(\phi+\phi_a)+t_{l_a}P_{l_a}(p_a)\cos(2\pi\zeta)
 +\sigma_a\Psi_a(\phi,\zeta)\\
 &=\sigma_a\bigl(V_a(\phi)+\eta_a\,\sign(\sigma_aD_a)\cos(2\pi\zeta)+\Psi_a(\phi,\zeta)\bigr).
\end{align*}
In the last equality we used that $P_{l_a}(p_a)$ has the sign
$s_{l_a}(p_a)=\sign C_a=\sign D_a$. This gives \eqref{eq:three-node}. The lattice
$\Lambda_a$ has the index $|\det\alpha|=N_a$; its coordinate projections are $\Z$ because
$h_a$ and $l_a$ are primitive vectors of\/ $\Gamma_a$, by Lemma~\ref{lem:node-clock}(b) at a
free turn and by Lemma~\ref{lem:datum}(a) at an old-wall node.

(a) The numbers $|A_a|$, $b_a$, $\sigma_aD_a$ satisfy \ref{A1}, because
$\sigma_aD_a+|A_a|b_a^2=\sigma_aC_a$ has the sign of $\sigma_aD_a$. The function $V_a$ is a
trigonometric polynomial with $V_a(0)=0$, and $x=0$ is its only point of maximum, which is
nondegenerate; this is \ref{A2}. Finally $\eta_a>0$.

(c) follows from (a), (b) and the cited statements, in which the common factor
$c_0=\sigma_a/\nu_a$ is admitted. (d) is the estimate \eqref{eq:node-estimate} together with
\eqref{eq:prep-real}; see Remark~\ref{rem:node-comments}(4).
\end{proof}

Thus the model at a node is exactly the corrected model of two active angles: the correction
$\Psi_a$ enters the normal form with its exact value, whatever the other corrections are,
and the error in (d) does not contain the norm of\/ $\mathsf W$. This is the role of the
interpolation in \eqref{eq:three-W}.

\begin{lemma}[the strengths]\label{lem:three-strengths}
The numbers $t_\kappa\in(0,1]$ can be chosen as in \ref{IV3} so that\/
$\|\mathsf P-V_0\|<\frac12\Delta_O$ and, at every node $a$, the number $\eta_a$ does not exceed
the number $\eta_0$ of Theorem~\textup{\ref{thm:active}} for the data
$(|A_a|,b_a,\sigma_aD_a,V_a)$.
\end{lemma}

\begin{proof}
Let $\kappa_1,\kappa_2,\dots$ be the new rows in the order of decreasing seniority. When
$t_{\kappa_j}$ is chosen, the strengths of the senior rows are known. If $\kappa_j$ is the
junior row of a node $a$, the senior row of $a$ is an old row or one of the rows
$\kappa_1,\dots,\kappa_{j-1}$, so the function $V_a$ and the number $\eta_0$ of the node are
known, and the requirement $\eta_a\le\eta_0$ is an upper bound for $t_{\kappa_j}$, because
$P_{\kappa_j}(p_a)\ne0$. There are finitely many such bounds. To them we add the bounds
\[
 t_{\kappa_j}\le1,\qquad
 t_{\kappa_j}\,\bigl\|P_{\kappa_j}\cos(2\pi\kappa_j\cdot\theta)\bigr\|<2^{-j-1}\Delta_O ,
\]
in which the norm is finite, because $P_{\kappa_j}$ is a polynomial. A row which is chosen
later does not change the models of the nodes considered before: it is not resonant there.
\end{proof}

\subsection{The edges}\label{ss:three-edges}
Let $(\Pi,\seg)$ be a segment of one of the routes with the row $\kappa$, and let
$\hat\seg(E)$ be the continuation of its extended arc to the level $E$. In a clock chart
adapted to\/ $\Pi$, in which $\kappa$ is the first row, the strong angle is
$\psi=\kappa\cdot\theta$. We apply the results of Section~\ref{sec:edges} with
$\vartheta=1$, so that $d=\sqrt\lambda$, with zero in the role of the function denoted
there by $V_0$, with\/ $\mathsf P$ in the role of $V_1$, and with
\[
 R_0=\mathsf W+(B-B_*) ,
\]
which is the decomposition $F=\lambda(\mathsf P+R_0)$ of \eqref{eq:prep-lambda}. The rows
are primitive vectors and $\cK_{\mathrm{new}}$ is disjoint from $\cK$; hence the only
harmonics of\/ $\mathsf P$ whose wave vectors belong to $\Gamma_\Pi=\Z\kappa$, that is,
which are resonant along the whole segment, are $\pm\kappa$. Hence the strong potential
\eqref{eq:strong-potential} at a point $p_b$ of the edge is
\begin{equation}\label{eq:three-Vs}
 V_s(\psi)=\frac{t_\kappa\,P_\kappa(p_b)}{\nu(p_b)}\,\cos(2\pi\psi) ,
\end{equation}
and the strong matrix is the number $\mathsf K=\cQ_{p_b}(\kappa,\kappa)/\nu(p_b)$, by
Lemma~\ref{lem:level}(c). Since $s_\kappa P_\kappa>0$ on $C_\kappa$, we have
$\mathsf K\,V_s''(0)<0$: the point $\psi=0$ is a saddle of the strong system, a pendulum,
at all the points of the arc and for all the energies close to $E_*$. Its separatrices are
the loops, and for one degree of freedom they are transverse in the level.

The points of the arc $\hat\seg$ at which a vector of the spectrum of\/ $\mathsf P$ which
does not belong to $\Gamma_\Pi=\Z\kappa$ is resonant are called \emph{exceptional}; the
vectors of the spectrum in $\Gamma_\Pi$ are $\pm\kappa$ and possibly $0$. By the facts (i)--(iii) these are
the nodes on the arc and the points of the sets $F_{\kappa'}$ on it; the fold points are not
exceptional. Near a node we use the node chart adapted to\/ $\Pi$ and the weak action $u$
measured from the node, as in Section~\ref{ss:edge-node}, with the numbers $u_0$, $b_0$
of \eqref{eq:edge-twist}, \eqref{eq:edge-divisors} for the spectrum of\/ $\mathsf P$.

\begin{proposition}[the edges]\label{prop:three-edges}
Let the objects \ref{I3}--\ref{III3} be chosen, and let $r\ge0$ and $\rho_{\mathrm e}>0$.
There are numbers $C_0$ and $\bar\rho_F>0$, depending on these data only, and for every
$\rho_F\in(0,\bar\rho_F]$ a number $C_F$, with the following property. Let any strengths
$t_\kappa\in(0,1]$ \textup{(}step \ref{IV3}\textup{)}, the objects \ref{V3}, \ref{VI3} and a
number $M_0\ge1/b_0$ be chosen. There are $\lambda_0>0$ and an interval $\cI\ni E_*$ such that
for $F=aw$ with $\lambda\le\lambda_0$ and with
$C_0(\|\mathsf W\|+\|B_*\|\,\|w-w_*\|)\le1$, for $E\in\cI$ and for every point $p_b$ of an arc
$\hat\seg(E)$, with the row $\kappa$, the conclusions of
Proposition~\textup{\ref{prop:edge-field}} hold, with the width $\rho_{\mathrm e}$, in the
following form. The Hamiltonian is \eqref{eq:edge-field} with the strong potential
\eqref{eq:three-Vs} and
\[
 \|G\|_{C^r}\le C_0\,\bigl(\|\mathsf W\|+\|B_*\|\,\|w-w_*\|+\mathsf e(p_b)\bigr)
 +C_F\,\sqrt\lambda ,
\]
and the shift of the momenta is bounded by $C_0\,d\,\sigma_b$ in $C^{r+1}$, where $\sigma_b$
is the number \eqref{eq:sigma-b} computed for the harmonics which are removed. The term\/
$\mathsf e(p_b)$ and the harmonics removed by the shift of the momenta are:
\begin{enumerate}[label=\textup{(\alph*)},leftmargin=*]
\item \emph{Ordinary points.} If the distance from $p_b$ to the exceptional points of the arc
is at least $\rho_F$, all the harmonics of\/ $\mathsf P$ whose wave vectors do not belong to
$\Z\kappa$ are removed, and\/ $\mathsf e=0$.
\item \emph{Foreign resonances.} If $p_b$ is within $\rho_F$ of the continuation of a point
of $F_{\kappa'}$, the harmonics $\pm\kappa'$ are not removed, and
\[
 \mathsf e=t_{\kappa'}\,\bigl(\rho_F+|E-E_*|+\sqrt\lambda\bigr)^4 .
\]
\item \emph{The senior side of a free turn.} If $\kappa=h_a$ is the senior row of a free turn
$a$ and\/ $|u_b|\le u_0$, the harmonics $\pm l_a$ of the junior row are not removed, and\/
$\mathsf e=t_{l_a}$. This includes the node itself, $u_b=0$.
\item \emph{The junior side of a node.} If $\kappa=l_a$ is the junior row of a node $a$ and
$M_0\sqrt\lambda\le|u_b|\le u_0$, all the harmonics whose wave vectors do not belong to
$\Z\kappa$ are removed, $\mathsf e=1/M_0$, and $d\sigma_b\le\max\bigl(2d,\,d/(b_0|u_b|)\bigr)$.
\end{enumerate}
The constant $C_0$ does not depend on the strengths, $\rho_F$, $M_0$, the cuts and the
corrections. For
$\rho_F\le\bar\rho_F$ the $\rho_F$-neighbourhoods of the exceptional points on the arcs are
pairwise disjoint and those of the nodes lie in the sets $\{|u_b|\le u_0\}$; thus the four
cases cover the arcs, except the parts\/ $|u_b|<M_0\sqrt\lambda$ of the junior sides of the
nodes, which are described by the charts of the nodes \textup{(}Figure~\ref{fig:three-zones}\textup{)}.
\end{proposition}

\input{figures/fig-three-zones}

\begin{proof}
The hypothesis \ref{F1} holds with $\mathsf S_0=\varnothing$, with the spectrum $\mathsf S_1$
of\/ $\mathsf P$, which consists of the spectrum of $V_0$ and of the vectors $\pm\kappa$,
$\kappa\in\cK_{\mathrm{new}}$, and does not depend on the strengths, and with the constant
$C_1$ equal to the largest of the $C^{r+4}$-norms of the coefficients of $V_0$ and of the
polynomials $P_\kappa$ on the domain, because the strengths are at most one. The hypothesis
\ref{F2} holds with $\xi\le C(\|\mathsf W\|+\|B_*\|\,\|w-w_*\|)$, by \eqref{eq:real-norms}
and \eqref{eq:prep-real}. The arcs are covered by finitely many charts, and the constant of
Proposition~\ref{prop:edge-field}, which bounds also the shift of the momenta, depends only
on $r$, $\rho_{\mathrm e}$, $C_1$, the spectra and the charts, that is, on
\ref{I3}--\ref{III3}, $r$ and $\rho_{\mathrm e}$; $C_0$ is taken at least as large as this
constant. The numbers $u_0$, $b_0$ and the lower bounds for the divisors used below depend
only on the spectrum and on the arcs. In the bound of
Proposition~\ref{prop:edge-field} we have $\vartheta=1$ and $d=\sqrt\lambda$, so it remains
to estimate $d\,\sigma_b$ and the terms \eqref{eq:edge-kept} of the harmonics which are not
removed.

(a) The divisors $\kappa_y\Omega+\kappa_t$ of the vectors of the spectrum of\/ $\mathsf P$
which do not belong to $\Z\kappa$ are continuous functions of the point of the arc and of
the energy,
and on the level $E_*$ they vanish only at the exceptional points. By the last paragraph
of Section~\ref{ss:three-old} the same is true on the nearby levels for the continued
points. Hence on the set in question they are bounded away from zero, and
$d\sigma_b\le C(\rho_F)\sqrt\lambda$, where $C(\rho_F)$ depends only on $\rho_F$ and on the
arcs; this is the term with $C_F$.

(b) At a point $z\in F_{\kappa'}$ on the arc no vector of the spectrum outside $\Z\kappa$
other than $\pm\kappa'$ is resonant: by Theorem~\ref{thm:routes}(d)(iii) the only elements
of\/ $\cK\cup\cK_{\mathrm{new}}$ which are resonant at $z$ are $\kappa$ and $\kappa'$.
Hence for small $\rho_F$ the other divisors are bounded away from zero near $z$, and
Remark~\ref{rem:edge-field}(5) applies with\/ $\mathsf S'=\{\pm\kappa'\}$. The coefficient
$t_{\kappa'}P_{\kappa'}$ vanishes at $z$ with its derivatives of orders at most three, and
the continuation of $z$ to the level $E$ is at a distance at most $C|E-E_*|$ from $z$, so
by \eqref{eq:prep-zero} the term \eqref{eq:edge-kept} is at most
$Ct_{\kappa'}(\rho_F+|E-E_*|+\sqrt\lambda)^4$, with a constant $C$ which depends only on
$P_{\kappa'}$ and on the constant of Proposition~\ref{prop:edge-field}.

(c) By \eqref{eq:edge-divisors} the divisors of the vectors which are not resonant at the
node are at least $\frac12$ for\/ $|u_b|\le u_0$, so that $d\sigma_b\le2d$. The vectors of
the spectrum which are resonant at the node and not along the edge are $\pm l_a$, by (i).
We apply Remark~\ref{rem:edge-field}(5) with\/ $\mathsf S'=\{\pm l_a\}$; the term
\eqref{eq:edge-kept} is at most $Ct_{l_a}$, where $C$ depends only on the polynomial
$P_{l_a}$ and on the constant of Proposition~\ref{prop:edge-field}.

(d) This is Corollary~\ref{cor:edge-node} with $\vartheta=1$ and $\mathfrak d=d$; the bound
for $d\sigma_b$ is the one obtained in its proof.
\end{proof}

The proposition fixes the order in which the edges are treated. Its constants $C_0$ and
$\bar\rho_F$ do not depend on the strengths: the strengths enter \ref{F1} only through the
bound $C_1$, and the spectrum of\/ $\mathsf P$ and the exceptional points do not depend on
them. The width $\rho_{\mathrm e}$ is also fixed before the strengths: by \eqref{eq:three-Vs}
and the value of\/ $\mathsf K$, the loops of the strong system, which are its separatrices, lie
in the set
\[
 |P|\le2\,\Bigl(\frac{t_\kappa\,|P_\kappa(p_b)|}{|\cQ_{p_b}(\kappa,\kappa)|}\Bigr)^{1/2}
 \le2\,\max\Bigl(\frac{|P_\kappa|}{|\cQ(\kappa,\kappa)|}\Bigr)^{1/2},
\]
where the maximum is taken over the rows $\kappa$ and over a compact neighbourhood of
$C_\kappa$ on which $\cQ(\kappa,\kappa)\ne0$; so a width which contains the loops of all the
edges is known after \ref{III3}. The admissible error of an edge is determined by its strong
system, that is, by the strength $t_\kappa$ of its own row, through
Proposition~\ref{prop:edge-graph}. Accordingly, the thresholds of the edges are taken in
Part~VI separately for each row $\kappa$, for the compact family of the strong systems of the
arcs of this row, and they are fixed right after $t_\kappa$. On the senior side of a free
turn $a$ the junior harmonic must be within the admissible error of the row $h_a$: the
requirement that $C_0t_{l_a}$ be below a fixed fraction of it is one of the upper bounds for
the strength of the junior row of the kind foreseen in \ref{IV3}, and it involves only the
objects \ref{I3}--\ref{III3}, $r$, $\rho_{\mathrm e}$ and the senior row. Altogether, the
strength of the junior row of a node is bounded by the minimum of\/ $1$, of the bounds of
Lemma~\ref{lem:three-strengths} and of the bounds added in Part~VI; each of them is a
positive number determined by the objects \ref{I3}--\ref{III3}, by $r$, $\rho_{\mathrm e}$,
$C_0$ and by the strengths of the senior rows, so the minimum is positive and the choice is
possible. On the junior side
the senior harmonic is not small, and the edge chart is used only beyond $M_0$ units from the
node, where $M_0$ is determined by the admissible error of the junior row; the cut of the node
must lie beyond this distance. Near a foreign resonance the radius $\rho_F$ is chosen after
the strengths, according to the admissible error of the edge on which the point lies. The
correction\/ $\mathsf W$ enters only through its norm; its harmonics are not removed
anywhere.

\begin{remark}\label{rem:three-strong-W}
Some harmonics of\/ $\mathsf W$ are multiples of $\kappa$ and are resonant along the whole
segment. They can be included in the strong potential instead of the error: for a small\/
$\|\mathsf W\|$ the function \eqref{eq:three-Vs} with this addition still has a
nondegenerate critical point near $\psi=0$ which is a saddle of the strong system. This form
is used at the folds in Part~VII.
\end{remark}

\subsection{The cuts}\label{ss:three-cuts}
On the junior side of a node the same solutions are described by the model of the node and
by the edge chart; the two descriptions are compared at the cut. Let $a$ be a node, and
consider the edge of its junior row. In the notation of Lemma~\ref{lem:beta}(b), with the
angles $x=\phi+\phi_a=h_a\cdot\theta$ and $\psi=\zeta=l_a\cdot\theta$ of the two active
rows, there are a weak angle $y$ of the edge and an integer $\ell$ with
\[
 h_a\cdot\theta=N_a\,y+\ell\,\psi :
\]
at a free turn by Lemma~\ref{lem:node-clock}(b); at an old-wall node $N_a=1$ and
$\Gamma_a=\Z h_a\oplus\Z l_a$ by Lemma~\ref{lem:datum}(a), and we take $y=h_a\cdot\theta$ and
$\ell=0$. Let
\[
 \beta_a=\frac{A_ab_a}{C_a},\qquad
 I_{a,\varepsilon}=\varepsilon\,\sqrt{\frac{2e_a}{|A_a|}}\;\frac{C_a}{D_a}\qquad
 (\varepsilon=\pm1) ;
\]
by \eqref{eq:active-far-end} the number $I_{a,\varepsilon}$ is the approximate value of the
momentum $I_{\mathsf m}$ on the cycle of the level $\mathcal E_{\mathrm{cut}}$ of the model\/
$\mathsf H_a$ with the direction $\varepsilon$, that is, in the family $\gamma^\varepsilon$,
respectively $\gamma^\varepsilon_{\mathrm{out}}$, of Theorem~\ref{thm:active}.

\begin{proposition}[the cuts]\label{prop:three-cuts}
Let the objects \ref{I3}--\ref{VI3} be chosen, let $a$ be a node and $\varepsilon=\pm1$. Let
$d=\sqrt\lambda$ and let $p_b$ be the point of the edge of the junior row on the level $E$
with the weak action $u_b=d\,N_a\,I_{a,\varepsilon}$, measured from the node. In terms of the
variables $(\phi,\zeta,I_{\mathsf m},J_{\mathsf m})$ of the model, the variables
\eqref{eq:edge-variables} of the edge chart at $p_b$ with the unit $d$, that is, the
variables before the shift of the momenta of Proposition~\ref{prop:edge-field}, are
\[
 \psi=\zeta,\qquad j=N_a\,(I_{\mathsf m}-I_{a,\varepsilon})+\varrho_1,\qquad
 P=J_{\mathsf m}+\beta_a\,I_{\mathsf m}+\varrho_2 ,
\]
where on every set\/
$|I_{\mathsf m}-I_{a,\varepsilon}|+|J_{\mathsf m}+\beta_aI_{\mathsf m}|\le\rho$ the functions
$\varrho_1,\varrho_2$ and their derivatives of the first order with respect to
$(\phi,\zeta,I_{\mathsf m},J_{\mathsf m})$ are bounded by $C_a'(d+|E-E_*|)$, with a constant
$C_a'$ depending on \ref{I3}--\ref{VI3} and on $\rho$. If $p_b$ lies in the domain of
Proposition~\textup{\ref{prop:three-edges}(d)}, the shift of the momenta of the edge chart
at $p_b$ is bounded in $C^{r+1}$ by
\begin{equation}\label{eq:three-cut-shift}
 C_0\Bigl(2d+\frac1{b_0\,N_a\,|I_{a,\varepsilon}|}\Bigr),
\end{equation}
where $C_0$ is the constant of Proposition~\textup{\ref{prop:three-edges}}. The twist of the
edge at the node is $\Omega'=A_aD_a/(\nu_aC_aN_a^2)\ne0$.
\end{proposition}

\begin{proof}
The model momenta are the actions conjugate to the angles $h_a\cdot\theta$,
$l_a\cdot\theta$, measured from the centre in the unit $d$, up to the shift
$d\,\partial_xU_*(x,t)$ of \eqref{eq:node-variables}, which is $O(d)$ with its derivatives
with respect to the angles; its derivative with respect to the time $s=dt$ of the node chart
is not small, and this is why only the derivatives with respect to the phase variables are
estimated. By
Lemma~\ref{lem:beta}(b), applied to the kinetic part of \eqref{eq:three-node}, the actions
conjugate to $(y,\psi)$ are $u=N_aI_{\mathsf m}$ and $v=J_{\mathsf m}+\ell I_{\mathsf m}$ in
the same unit, and $v+\beta'u=J_{\mathsf m}+\beta_aI_{\mathsf m}$. The formulas follow from
Lemma~\ref{lem:node-edge} with $\delta=d$, $I_w=N_aI_{\mathsf m}$,
$I_s=J_{\mathsf m}+\ell I_{\mathsf m}$ and $I_b=N_aI_{a,\varepsilon}$, whose remainder is
bounded as stated because $I_b$ is fixed. The twist is given by the same lemma, the kinetic
part being multiplied by $\sigma_a/\nu_a$. Finally, at $p_b$ we have
$|u_b|=dN_a|I_{a,\varepsilon}|$, so by Proposition~\ref{prop:three-edges}(d)
$d\sigma_b\le\max\bigl(2d,\,1/(b_0N_a|I_{a,\varepsilon}|)\bigr)$, and the shift of the
momenta is bounded by $C_0d\sigma_b$.
\end{proof}

By Theorem~\ref{thm:active}(iv), on the cycle of the level $\mathcal E_{\mathrm{cut}}$ the
quantities $N_a(I_{\mathsf m}-I_{a,\varepsilon})$, $J_{\mathsf m}+\beta_aI_{\mathsf m}$ and
$\zeta$ are bounded by $N_ac_1/\sqrt{e_a}$, $c_1/\sqrt{e_a}$ and $c_1/e_a$, with their
derivatives along the cycle. Thus, when the cut is far, the cycle is close in the variables
\eqref{eq:edge-variables} at $p_b$ to the circle $\{\psi=0,\ P=0,\ j=0\}$ of the saddle of
the strong system: for $e_a\ge1$ we have on it
$|j|+|P|+|\psi|\le(N_a+2)\,c_1/\sqrt{e_a}+2C_a'(d+|E-E_*|)$, an error which tends to zero
with $d$ and\/ $|E-E_*|$ once the cut is fixed. In the variables after the shift of the
momenta, in which the stations of Part~VI are taken, this bound increases by at most twice
\eqref{eq:three-cut-shift}. The part of \eqref{eq:three-cut-shift} which does not contain $d$
is, by the definition of $I_{a,\varepsilon}$,
\[
 \frac{C_0}{b_0N_a|I_{a,\varepsilon}|}
 =\frac{C_0\,|D_a|\,|A_a|^{1/2}}{\sqrt2\,b_0\,N_a\,|C_a|}\cdot\frac1{\sqrt{e_a}} ;
\]
it does not tend to zero with $d$ and is of the order of the deviations at the far end. The
cut lies in the domain of Proposition~\ref{prop:three-edges}(d) if
$d\,N_a|I_{a,\varepsilon}|\le u_0$, which is a condition on $\lambda$, and
\begin{equation}\label{eq:three-cut-far}
 N_a\,|I_{a,\varepsilon}|\ge M_0+1 .
\end{equation}
The requirements that the deviations and the shift be small, and \eqref{eq:three-cut-far},
are lower bounds for $e_a$ in terms of the objects \ref{I3}--\ref{IV3}, of $r$,
$\rho_{\mathrm e}$ and of the number $M_0$, which is determined by the junior edge. No lower
bound for the splitting of the invariant manifolds of the cycles at the cut is involved.

\subsection{End of the proof}\label{ss:three-end}
Steps \ref{I3}--\ref{III3} were carried out in Section~\ref{ss:three-old} and step \ref{IV3}
in Lemma~\ref{lem:three-strengths}; the width $\rho_{\mathrm e}$ is fixed between them, and
the numbers $\rho_F$ and $M_0$ after \ref{IV3} \textup{(}Figure~\ref{fig:order-three}\textup{)}. For step \ref{V3} we take $e_a$ not less
than the number $e_0$ of Theorem~\ref{thm:active} for the model\/ $\mathsf H_a$ with the
strength $\eta_a$, and so large that \eqref{eq:three-cut-far} holds.
For step \ref{VI3} let\/ $\mathsf S_a$ contain the set\/ $\mathsf S_\Psi$ of that theorem for
the cut $e_a$. The function\/ $\mathsf W$ of \eqref{eq:three-W} depends linearly on the
coefficients of the polynomials\/ $\Psi_a$, and by \eqref{eq:prep-interp-norm} its norm is
bounded by a constant times the largest of their absolute values; the constant depends on
the nodes and on the sets\/ $\mathsf S_a$. Hence for small coefficients\/
$\|\mathsf W\|<\frac14\Delta_O$ and $C_0\|\mathsf W\|\le\frac12$, which is one half of the
condition of Proposition~\ref{prop:three-edges} and involves only the objects
\ref{I3}--\ref{III3}, $r$ and $\rho_{\mathrm e}$; the coefficients are below the numbers
$\varrho_\Psi$ of Theorem~\ref{thm:active} and so small that
Proposition~\ref{prop:ends} applies in Proposition~\ref{prop:three-node}(c); and the
exceptional sets of that theorem have measure zero in the
spaces of the coefficients of the individual nodes, so their union over the nodes has
measure zero in the product. Then\/
$\|B_*-V_0\|\le\|\mathsf P-V_0\|+\|\mathsf W\|<\Delta_O$, and $w_*\in O'$. The function
$\mathsf W$ is real, and it belongs to $X$ because the functions $\ell_a$ are polynomials.
By Proposition~\ref{prop:three-node}(c) the models of all the nodes have the orbits of
Theorem~\ref{thm:active}, for both directions.

After step \ref{VI3} the corrected models of the nodes are known, with their cuts, and the
width $\rho$ of the node charts in Proposition~\ref{prop:three-node}(d) is chosen so large
that the sets\/ $|J|\le\rho$ contain the cycles of the models up to the cuts. For step
\ref{VII3} we take $O$, $\cI$ and $\bar a$ so small that $O\subset O'$, that
$\cI$ lies in the intervals of the node charts, of Proposition~\ref{prop:continuation} and
of Proposition~\ref{prop:three-edges}, that $\lambda=a/\|B_*\|$ is below the
thresholds $\lambda_0$ of Proposition~\ref{prop:three-node}, for this width, and of
Proposition~\ref{prop:three-edges}, for the auxiliary numbers, and that
$C_0\|B_*\|\,\|w-w_*\|\le\frac12$ on $O$, which together with the bound for\/ $\|\mathsf W\|$
gives the condition of Proposition~\ref{prop:three-edges}. The assertions of the theorem are
then those of the three propositions. \qed

\begin{remark}[what is not asserted]\label{rem:three-scope}
The theorem describes the system in finitely many charts, with errors which are small in
the units of the charts. It does not assert the existence of any orbit of the system of
$H+F$. In particular, the transverse homoclinic orbits and connections of the models
are those of the model systems; their persistence for the true return maps, the invariant
rings along the edges, and the comparison of the two descriptions at the cuts are the
subject of Part~VI, where the tolerances of the charts are fixed in the order described
after Proposition~\ref{prop:three-edges}.
\end{remark}

\section{Potentials along an edge}\label{sec:edge-potentials}

Let $n\ge4$, so that an edge has $l=n-2\ge2$ strong pairs. In an edge chart these pairs form,
up to the error, a mechanical system with $l$ degrees of freedom, whose kinetic matrix is
given by the integrable part and varies along the edge, possibly with an indefinite
signature, and whose potential is formed by the harmonics of the perturbation which are
resonant along the edge \textup{(}Proposition~\ref{prop:edge-field}\textup{)}. The dynamics
along the edge requires that this system have a saddle, to which
Proposition~\ref{prop:edge-graph} applies, and a homoclinic loop of the saddle which is
transverse in the level. Near the nodes the potential is dictated by the models of Part~IV.
In this section we show that prescribed potentials near the two ends of a piece of an edge
can be joined by a smooth family of trigonometric polynomials for which the saddle continues
along the whole piece and the piece is covered by finitely many intervals with loops. The
loop is not required to continue along the whole piece; it is changed on the overlaps.

\subsection{Strong systems}\label{ss:ep-systems}
Let $l\ge1$. A \emph{strong system} is a pair $(G,V)$, where $G$ is an invertible symmetric
$l\times l$ matrix and $V$ is a real function of class $C^3$ on $\T^l$. It defines the
Hamiltonian
\[
 \mathsf H_{G,V}(q,p)=\tfrac12\,p\cdot Gp+V(q)\qquad\text{on }\T^l\times\R^l
\]
with the form $dp\wedge dq$ and the equations $\dot q=Gp$, $\dot p=-\nabla V(q)$, so that
$\ddot q=-G\,\nabla V(q)$. We put
\[
 \mathsf B=G^{-1},\qquad\langle v,w\rangle_{\mathsf B}=v\cdot\mathsf Bw ;
\]
this form may be indefinite. The momentum of a solution is $p=\mathsf B\dot q$. The involution
$(q,p)\mapsto(q,-p)$ reverses the time. If $\gamma,c>0$, the solutions of the system
$(\gamma G,cV)$ are those of $(G,V)$ in the space of positions, described with the time
multiplied by $\sqrt{\gamma c}$; the notions introduced below are not affected by such a
change. The passage from $(G,V)$ to $(-G,-V)$ reverses the time in the phase space; the
solutions in the space of positions are the same, with the same time and with the momenta of
the opposite sign. In the edge chart
\eqref{eq:edge-field} the strong pairs are governed, up to the error term of that formula,
by the strong system formed by the matrix $\mathsf K$ and the strong potential $V_s$.

A point $q_\circ\in\T^l$ is a \emph{saddle} of $(G,V)$ if $\nabla V(q_\circ)=0$ and the
\emph{saddle operator}
\[
 \mathsf L=-G\,V''(q_\circ)
\]
has no eigenvalues on the half-line $(-\infty,0]$. The linearization of the system at
$(q_\circ,0)$ is $\delta\ddot q=\mathsf L\,\delta q$, so $(q_\circ,0)$ is a hyperbolic
equilibrium with stable and unstable manifolds of dimension $l$, and this is the hypothesis
of Proposition~\ref{prop:edge-graph}. The operator $\mathsf L$ is self-adjoint with respect
to the form $\langle\cdot,\cdot\rangle_{\mathsf B}$, because
$\langle\mathsf Lv,w\rangle_{\mathsf B}=-v\cdot V''(q_\circ)w$. The saddle is \emph{positive}
if\/ $\mathsf L$ is diagonalizable over $\R$ with positive eigenvalues. A \emph{loop} is an
orbit homoclinic to $(q_\circ,0)$; it is \emph{transverse in the level} in the sense of
\eqref{eq:loop-transverse}, with the first integral $\mathsf H_{G,V}$.

\begin{lemma}[variations]\label{lem:ep-variations}
Let\/ $\Gamma(t)=(q(t),p(t))$ be a loop of a saddle $q_\circ$ of a strong system $(G,V)$. The
loop is transverse in the level if and only if every solution $v(t)$ of the equation
\begin{equation}\label{eq:ep-variations}
 \ddot v=-G\,V''\bigl(q(t)\bigr)\,v
\end{equation}
such that $v(t)\to0$ and $\dot v(t)\to0$ as $t\to+\infty$ and as $t\to-\infty$ is a constant
multiple of $\dot q(t)$.
\end{lemma}

\begin{proof}
Let $a=\Gamma(0)$, let $\phi^t$ be the flow, and let $E^-$ be the space of the tangent
vectors $\xi$ at $a$ with $D\phi^t\xi\to0$ as $t\to-\infty$. It contains the tangent space of
the unstable manifold at $a$: the flow in the negative time contracts the local unstable
manifold to the equilibrium together with its tangent vectors. On the other hand, the
symplectic form is invariant, so its value on two vectors of $E^-$ is equal to its value on
their images, which tend to zero; thus $E^-$ is isotropic and its dimension is at most $l$.
Hence $E^-$ is the tangent space of the unstable manifold. In the same way the tangent space
of the stable manifold consists of the vectors whose images tend to zero as $t\to+\infty$.
The image $D\phi^t\xi$ of a vector $\xi=(\delta q,\delta p)$ is
$(v(t),\mathsf B\dot v(t))$, where $v$ is the solution of \eqref{eq:ep-variations} with the
corresponding initial values, and the vector of the flow corresponds to $v=\dot q$.
\end{proof}

We shall use two elementary facts about solutions which decay in both directions of time.
First, if\/ $\mathsf M$ is a constant operator without eigenvalues on $(-\infty,0]$, the
equation $\ddot w=\mathsf Mw$ has no bounded solutions on $\R$ except zero, because the
corresponding system of the first order has no exponents on the imaginary axis. Secondly, if
$\alpha_0\not\equiv0$ and $\alpha$ are solutions of a scalar equation $\ddot\alpha=f(t)\alpha$
with a bounded continuous $f$, and both tend to zero with their derivatives as $t\to-\infty$,
then $\alpha$ is a constant multiple of $\alpha_0$: the Wronskian
$\alpha\dot\alpha_0-\dot\alpha\alpha_0$ is constant and tends to zero.

We consider families depending on a parameter $\varsigma$, which in the applications is a
coordinate on a piece of an edge. Let\/ $\mathsf J$ be a compact interval. A \emph{family of
strong systems} over\/ $\mathsf J$ is a pair $(G(\varsigma),V_\varsigma)$, where $G$ is a
$C^\infty$ function of $\varsigma\in\mathsf J$ with values in the invertible symmetric
matrices and $V_\varsigma(q)$ is a $C^\infty$ function of $(\varsigma,q)$. A \emph{branch of
saddles} is a $C^\infty$ map $\varsigma\mapsto q_\circ(\varsigma)$ such that
$q_\circ(\varsigma)$ is a saddle of $(G(\varsigma),V_\varsigma)$; we write
$\mathsf L(\varsigma)$ and $\mathsf B(\varsigma)$ for the corresponding operators.

\begin{definition}\label{def:ep-loops}
Let $(G,V)$ be a family of strong systems over\/ $\mathsf J$ with a branch of saddles. A
\emph{loop family} over a compact interval\/ $\mathsf J'\subset\mathsf J$ is a family of
loops\/ $\Gamma(\varsigma)$ of the saddles $q_\circ(\varsigma)$, $\varsigma\in\mathsf J'$,
each of them transverse in the level, which is continuous in the following sense: there are
points $a(\varsigma)\in\Gamma(\varsigma)$ such that the solution of the system of $\varsigma$
with the initial value $a(\varsigma)$ depends continuously on $\varsigma$, uniformly on the
whole axis of time. The family $(G,V)$ is \emph{covered by loops} if\/ $\mathsf J$ is the
union of finitely many relatively open intervals whose closures carry loop families.
\end{definition}

The uniformity in the time excludes, for instance, a jump from a loop to a loop which makes
two rounds near it. The loops given by explicit formulas below have this property. So have
the loops given by Lemma~\ref{lem:loop-persist}: for a sequence of fields they converge to the
given loop uniformly in the time, together with the base points, and for a field which
depends continuously on a parameter they form a family which is continuous in this sense.
Indeed, on bounded intervals of time this follows from the continuity of the flows, and for
large times from the fact that these loops lie, from bounded times on, on the local stable
and unstable manifolds of the equilibria, which lie in small neighbourhoods of the equilibria
and depend continuously on the field.

\begin{lemma}[stability]\label{lem:ep-stability}
Let\/ $\Gamma(\varsigma)$, $\varsigma\in\mathsf J'$, be a loop family of a family $(G,V)$ with
the branch of saddles $q_\circ$. There is $\epsilon>0$ such that for every family $(G',V')$
over\/ $\mathsf J'$ with
\[
 |G'(\varsigma)-G(\varsigma)|+\|V'_\varsigma-V_\varsigma\|_{C^3(\T^l)}\le\epsilon\qquad
 (\varsigma\in\mathsf J')
\]
there are a branch of saddles $q'_\circ$ of $(G',V')$ and a loop family\/ $\Gamma'$ over\/
$\mathsf J'$, with $q'_\circ(\varsigma)$ and\/ $\Gamma'(\varsigma)$ close to
$q_\circ(\varsigma)$ and\/ $\Gamma(\varsigma)$. If $V'_\varsigma=V_\varsigma$ and
$G'(\varsigma)=G(\varsigma)$ for some $\varsigma$, then\/
$\Gamma'(\varsigma)=\Gamma(\varsigma)$.
\end{lemma}

\begin{proof}
A nondegenerate critical point of $V_\varsigma$ continues uniquely to the functions which
are close in $C^2$, smoothly in the parameter, and the saddle operator depends continuously
on the data; by the compactness of\/ $\mathsf J'$ the continued points are saddles if
$\epsilon$ is small. The Hamiltonian fields of the functions $\mathsf H_{G',V'}$ are close
in $C^2$ to those of\/ $\mathsf H_{G,V}$ on the compact sets. By
Lemma~\ref{lem:loop-persist}, applied to sequences, for every $\varsigma_0\in\mathsf J'$
there are a neighbourhood of the point $a(\varsigma_0)$ in the phase space and numbers
$\epsilon(\varsigma_0),\delta(\varsigma_0)>0$ such that for\/
$|\varsigma-\varsigma_0|\le\delta(\varsigma_0)$ and for every system which is
$\epsilon(\varsigma_0)$-close to $(G(\varsigma),V_\varsigma)$ the traces of the unstable
and of the stable manifold of the continued saddle on a section through $a(\varsigma_0)$
have exactly one common point in this neighbourhood, the intersection is transversal in the
level, and the loop through this point is close to\/ $\Gamma(\varsigma)$. We cover\/
$\mathsf J'$ by finitely many such intervals and take for $\epsilon$ the smallest of the
corresponding numbers. On the overlap of two intervals, with the centres $\varsigma_1$ and $\varsigma_2$, the two
loops obtained for $(G',V')$ coincide. Indeed, the loop obtained for $\varsigma_1$ is close
to\/ $\Gamma(\varsigma)$ uniformly in the time, by the remark after
Definition~\ref{def:ep-loops}, and so is\/ $\Gamma(\varsigma)$ to\/ $\Gamma(\varsigma_2)$,
because the family\/ $\Gamma$ is continuous in the sense of that definition. Hence the loop
crosses the section through $a(\varsigma_2)$
at a point of the neighbourhood of $a(\varsigma_2)$, and this point is reached from the
local unstable manifold, and is carried to the local stable one, in times close to those
for\/ $\Gamma(\varsigma_2)$. Thus it is a common point of the two traces to which the
uniqueness for $\varsigma_2$ applies. The uniqueness gives also the last assertion and the
continuity of the family\/ $\Gamma'$ in the sense of Definition~\ref{def:ep-loops}.
\end{proof}

\subsection{Straight loops}\label{ss:ep-straight}
The simplest potentials with a loop are obtained as follows. Let $\Sym_l$ be the space of
the symmetric $l\times l$ matrices; for $v\in\R^l$ the matrix $v\otimes v$ has the entries
$v_iv_j$.

\begin{lemma}\label{lem:ep-squares}
Let $m\in\Z^l$ be a primitive vector.
\begin{enumerate}[label=\textup{(\alph*)},leftmargin=*]
\item The matrices $v\otimes v$ with $v\in\Z^l$, $v\cdot m=1$, span\/ $\Sym_l$.
\item The matrices $v\otimes v$ with $v\in\Z^l$, $v\cdot m=0$, span the space
$\{T\in\Sym_l:\ Tm=0\}$.
\end{enumerate}
\end{lemma}

\begin{proof}
We use the pairing $(S,T)\mapsto\operatorname{tr}(ST)$ on $\Sym_l$, for which
$\operatorname{tr}(S\,v\otimes v)=v\cdot Sv$, and the fact that a polynomial which vanishes
on a translate of a lattice of full rank in an affine space vanishes on this space.

(a) Since $m$ is primitive, the integer points of the hyperplane $\{v\cdot m=1\}$ form a
translate of the lattice $\Z^l\cap m^\perp$ of rank $l-1$. If $S$ is orthogonal to all the
matrices in question, the quadratic form of $S$ vanishes on this hyperplane, hence, being
homogeneous, on the set $\{v\cdot m\ne0\}$, and $S=0$.

(b) The matrices in question satisfy $Tm=0$. If $S$ is orthogonal to all of them, its
quadratic form vanishes on the hyperplane $m^\perp$, so it is the product of $m\cdot v$ and
of a linear form: $S=m\otimes c+c\otimes m$ with some $c\in\R^l$. Such matrices form a space
of dimension $l$, and each of them is orthogonal to the space $\{Tm=0\}$, because
$\operatorname{tr}(ST)=2\,c\cdot Tm$. Since the latter space has the dimension
$\dim\Sym_l-l$, its orthogonal complement consists of these matrices only, and the assertion
follows.
\end{proof}

For a primitive $m$ we fix finite sets\/ $\mathsf V_1\subset\{v\in\Z^l:\ v\cdot m=1\}$ and\/
$\mathsf V_0\subset\{v\in\Z^l:\ v\cdot m=0\}$ such that the matrices $v\otimes v$,
$v\in\mathsf V_1$, form a basis of\/ $\Sym_l$ and those with $v\in\mathsf V_0$ a basis of
$\{Tm=0\}$. Let $G$ be an invertible symmetric matrix with
\[
 b_0=m\cdot\mathsf Bm\ne0 ,\qquad\text{and put}\qquad m^\flat=\mathsf Bm,\qquad
 \mathsf C_1=\frac{m^\flat\otimes m^\flat}{b_0},\qquad\mathsf C_0=\mathsf B-\mathsf C_1 .
\]
Then $m^\flat\cdot m=b_0$ and $\mathsf C_0m=0$. Let $c_v$ be the coordinates of\/ $\mathsf C_1$ in
the first basis and of\/ $\mathsf C_0$ in the second one; they are linear functions
of\/ $\mathsf C_1$ and\/ $\mathsf C_0$, hence rational functions of the entries of $G$. We put
\begin{equation}\label{eq:ep-straight}
 V^m_G(q)=\frac1{4\pi^2}\sum_{v\in\mathsf V_0\cup\mathsf V_1}c_v\,
 \bigl(\cos(2\pi\,v\cdot q)-1\bigr).
\end{equation}

\begin{lemma}[straight loop]\label{lem:ep-straight}
The point $q=0$ is a positive saddle of the strong system $(G,V^m_G)$ with\/
$\mathsf L=1$. The curve
\begin{equation}\label{eq:ep-straight-loop}
 q=m\,\tau(t),\qquad p=m^\flat\,\dot\tau(t),\qquad\tau(t)=\frac2\pi\arctan e^{t},
\end{equation}
is a loop of this saddle, transverse in the level. It is an embedded circle in $\T^l$,
which passes through the point $q=0$ only for $\tau\in\Z$.
\end{lemma}

\begin{proof}
We have $\nabla V^m_G=-\frac1{2\pi}\sum c_v\,v\,\sin(2\pi v\cdot q)$ and
$(V^m_G)''=-\sum c_v\,v\otimes v\,\cos(2\pi v\cdot q)$. On the line $q=m\tau$ we have
$v\cdot q=\tau$ for $v\in\mathsf V_1$ and $v\cdot q=0$ for $v\in\mathsf V_0$. Since
$\sum_{\mathsf V_1}c_v\,v=\mathsf C_1m=m^\flat$, we get
\[
 \nabla V^m_G(m\tau)=-\frac{\sin(2\pi\tau)}{2\pi}\,m^\flat,\qquad
 (V^m_G)''(m\tau)=-\mathsf C_0-\cos(2\pi\tau)\,\mathsf C_1 .
\]
In particular $(V^m_G)''(0)=-\mathsf B$ and\/ $\mathsf L=G\mathsf B=1$. Since $Gm^\flat=m$, the
line is invariant, and on it $\ddot\tau=\sin(2\pi\tau)/(2\pi)$. This is a pendulum with the
saddle $\tau=0$, and $\dot\tau=\sin(\pi\tau)/\pi$ on its separatrix from $\tau=0$ to
$\tau=1$, which is the function \eqref{eq:ep-straight-loop}. The circle $\{m\tau\}$ is
embedded because $m$ is primitive.

For the transversality we use Lemma~\ref{lem:ep-variations}. We have
$G\mathsf C_1=m\otimes m^\flat/b_0$ and $G\mathsf C_0=1-m\otimes m^\flat/b_0$. Writing
$v=\alpha m+w$ with $m^\flat\cdot w=0$, so that $\alpha=m^\flat\cdot v/b_0$, we obtain from
\eqref{eq:ep-variations}
\[
 \ddot w=w,\qquad\ddot\alpha=\cos\bigl(2\pi\tau(t)\bigr)\,\alpha .
\]
A solution which decays in both directions has $w=0$, and its component $\alpha$ is a
multiple of the solution $\dot\tau$ of the second equation, by the two facts stated after
Lemma~\ref{lem:ep-variations}.
\end{proof}

The function \eqref{eq:ep-straight} is a trigonometric polynomial with the fixed spectrum
$\pm(\mathsf V_0\cup\mathsf V_1)\cup\{0\}$, whose coefficients depend smoothly on $G$ as long
as $m\cdot\mathsf Bm\ne0$. A primitive $m$ with $m\cdot\mathsf Bm\ne0$ exists for every
invertible $G$, since a nonzero quadratic form does not vanish on all the primitive vectors.

\subsection{Short loops}\label{ss:ep-short}
Near a positive saddle a loop can be created by a small local change of the potential. Let
$q_\circ$ be a positive saddle of a strong system $(G,V)$, and let $e\in\R^l$ be an
eigenvector of\/ $\mathsf L$ with
\begin{equation}\label{eq:ep-axis}
 \mathsf Le=\beta\,e,\qquad\beta>0,\qquad\langle e,e\rangle_{\mathsf B}=\sigma\in\{1,-1\}.
\end{equation}
The $\mathsf B$-orthogonal complement $e^\perp$ of $e$ is invariant under\/ $\mathsf L$ and
complementary to $\R e$. We fix once and for all a $C^\infty$ function $g$ on $\R$ with the
support in $(1,3)$ such that
\[
 g(u)<1\ \ (0\le u<2),\qquad g(2)=1,\qquad g'(2)>0 ,
\]
and a $C^\infty$ function $\chi_0$ on $[0,\infty)$ with values in $[0,1]$, equal to one on
$[0,\frac12]$ and to zero on $[1,\infty)$. For $\rho>0$ and $r_\chi>0$ the \emph{insertion}
along $e$ is the function
\begin{equation}\label{eq:ep-insertion}
 \Phi(q)=\tfrac12\,\rho^2\,\sigma\beta\,u^2\,g(u)\,\chi_0\bigl(|w|/r_\chi\bigr),\qquad
 \text{where}\quad q=q_\circ+\rho\,(u\,e+w),\quad w\in e^\perp ,
\end{equation}
extended by zero; here $|w|$ is the Euclidean norm. Its support lies in the ball of radius
$\rho\,(3|e|+r_\chi)$ around $q_\circ$ and at a distance at least $\rho\,(|e|-r_\chi)$ from
$q_\circ$, and it projects injectively to the torus if $\rho$ is small. For a point of the
support the distance from $q-q_\circ$ to the line $\R e$ is at most
$r_\chi(|e|-r_\chi)^{-1}|q-q_\circ|$: the support lies in a narrow cone around the ray
$\R_+e$ if $r_\chi$ is small.

\begin{lemma}[short loops]\label{lem:ep-short}
Let\/ $\mathfrak P$ be a compact metric space. For $\pi\in\mathfrak P$ let $(G_\pi,V_\pi)$ be
a strong system with a positive saddle $q_\pi$ and a vector $e_\pi$ satisfying
\eqref{eq:ep-axis} with numbers $\beta_\pi$ and $\sigma_\pi$, and let\/ $\Xi_\pi$ be a
function of class $C^3$ on $\R^l$ whose support lies in a fixed ball $\{|Q|\le R_\Xi\}$ and
is at a distance at least $c>0$ from the segment $\{u\,e_\pi:\ 0\le u\le2\}$. Suppose that
$G_\pi$, $q_\pi$, $e_\pi$ depend continuously on $\pi$, that $V_\pi$ depends continuously on
$\pi$ in $C^3(\T^l)$ and\/ $\Xi_\pi$ in $C^2(\R^l)$, and let $r_\chi<\min_\pi|e_\pi|$. There is
$\rho_0>0$ such that for $0<\rho\le\rho_0$ and every $\pi$ the strong system with the matrix
$G_\pi$ and the potential
\[
 V_{\pi,\rho}(q)=V_\pi(q)+\Phi_\pi(q)+\rho^2\,\Xi_\pi\bigl((q-q_\pi)/\rho\bigr),
\]
where $\Phi_\pi$ is the insertion \eqref{eq:ep-insertion} along $e_\pi$ and the last two terms,
whose supports lie in a small ball around $q_\pi$, are regarded as functions on $\T^l$, has
the saddle
$q_\pi$ with the same saddle operator and a loop\/ $\Gamma_{\pi,\rho}$ of it, transverse in
the level, whose projection to the space of positions lies in the
$\frac12c\rho$-neighbourhood of the segment $q_\pi+\rho\,[0,2]\,e_\pi$. The loop depends
continuously on $\pi$.
\end{lemma}

\begin{proof}
The additional terms vanish near $q_\pi$, so the saddle and its operator do not change. In
the variables $Q=(q-q_\pi)/\rho$, $P=p/\rho$ the system is Hamiltonian with respect to
$dP\wedge dQ$, with the same time and with the Hamiltonian
\[
 \mathsf h_{\pi,\rho}=\tfrac12\,P\cdot G_\pi P+\frac{V_\pi(q_\pi+\rho Q)-V_\pi(q_\pi)}{\rho^2}
 +\tfrac12\,\sigma\beta\,u^2g(u)\,\chi_0\bigl(|w|/r_\chi\bigr)+\Xi_\pi(Q),\qquad Q=ue_\pi+w .
\]
As $\rho\to0$, the second term tends in $C^2$ on the compact sets, uniformly in $\pi$, to
$\frac12Q\cdot V_\pi''(q_\pi)Q=-\frac12\langle\mathsf L_\pi Q,Q\rangle_{\mathsf B}
=-\frac12\sigma\beta u^2-\frac12\langle\mathsf L_\pi w,w\rangle_{\mathsf B}$. Let\/
$\mathsf h_{\pi,0}$ be the limit function. It is a Hamiltonian of the same mechanical form on
$\R^l\times\R^l$, with a potential which is not periodic; Lemma~\ref{lem:ep-variations} and
its proof apply to it without changes. Near the segment $\{u\,e_\pi:\ 0\le u\le2\}$ the term\/
$\Xi_\pi$ vanishes and $\chi_0=1$. Hence a solution of the limit system which starts on the
plane $\{w=0,\ \dot w=0\}$ stays on it as long as $0\le u\le2$, and on it
\[
 \tfrac12\,\dot u^2-\tfrac12\,\beta\,u^2\bigl(1-g(u)\bigr)=\mathrm{const} .
\]
On the level of the equilibrium $\dot u^2=\beta u^2(1-g(u))$. The right-hand side is
positive for $0<u<2$ and has a simple zero at $u=2$, where
$\ddot u=-2\beta g'(2)<0$. Hence the solution which leaves the equilibrium along the ray
$u>0$ reaches the point $u=2$ in a finite time, stops there, and returns along the same
segment by the symmetry with respect to the reversal of the time. This is a loop\/
$\Gamma_{\pi,0}$ of the limit system, whose positions fill the segment
$\{ue_\pi:\ 0\le u\le2\}$; the term\/ $\Xi_\pi$ vanishes near it.

The loop\/ $\Gamma_{\pi,0}$ is transverse in the level. Indeed, near the segment the
equations in variations are $\delta\ddot w=\mathsf L_\pi\delta w$ on $e_\pi^\perp$ and a
scalar equation $\delta\ddot u=f(t)\,\delta u$, of which $\dot u$ is a solution; so the
criterion of Lemma~\ref{lem:ep-variations} holds by the two facts stated after that lemma.
Note that the vector of the flow does not vanish at the turning point, where $\dot u=0$ and
$\ddot u\ne0$.

Now we apply Lemma~\ref{lem:loop-persist} to sequences $\rho_i\to0$, $\pi_i\to\pi$ and to the
functions\/ $\mathsf h_{\pi_i,\rho_i}$ on a bounded neighbourhood of the closure of\/
$\Gamma_{\pi,0}$ whose points have positions in the $\frac12c$-neighbourhood of the segment;
there the terms\/ $\Xi$ vanish, and the functions converge in $C^2$. The lemma
gives for small $\rho$ a loop of\/ $\mathsf h_{\pi,\rho}$ which is transverse in the level
and close to\/ $\Gamma_{\pi,0}$, uniformly in $\pi$, and which depends continuously on $\pi$
by the uniqueness part of that lemma. In the original variables this is the assertion.
\end{proof}

The positions of the loop of the lemma pass twice through the same region, with opposite
momenta. Sections which separate the two passages are taken in the phase space.

\subsection{Ends}\label{ss:ep-ends}
The following data are required near an end of a piece of an edge.

\begin{definition}[end datum]\label{def:ep-end}
Let $(G,V)$ be a family of strong systems over a compact interval\/ $\mathsf J_0$ with a
branch $q_\circ$ of positive saddles. An \emph{end datum} for it consists of
\begin{enumerate}[label=\textup{(E\arabic*)},leftmargin=*]
\item\label{E1e} a loop family\/ $\Gamma(\varsigma)$ over\/ $\mathsf J_0$;
\item\label{E2e} a $C^\infty$ map $f:\mathsf J_0\to\R^l$, the \emph{free axis}, such that
$\mathsf L(\varsigma)f(\varsigma)=\beta(\varsigma)f(\varsigma)$ with $\beta(\varsigma)>0$,
and $\langle f,f\rangle_{\mathsf B(\varsigma)}=\sigma$ with a constant $\sigma=\pm1$;
\item\label{E3e} numbers $r_0\in(0,\frac14)$ and $c_0\in(0,1)$ such that for every
$\varsigma\in\mathsf J_0$ and every point $(q,p)\in\Gamma(\varsigma)$ with\/
$|q-q_\circ(\varsigma)|\le r_0$
\[
 \dist\bigl(q-q_\circ(\varsigma),\,\R f(\varsigma)\bigr)\ge c_0\,|q-q_\circ(\varsigma)| ,
\]
where $q-q_\circ(\varsigma)\in\R^l$ is the lift of smallest norm.
\end{enumerate}
\end{definition}

Thus near the saddle the positions of the loop avoid a double cone around the free axis.
The conditions do not change if $f$ is replaced by $-f$. We describe the three kinds of
ends which occur.

\begin{lemma}[straight end]\label{lem:ep-end-straight}
Let $G$ be a $C^\infty$ function on a compact interval\/ $\mathsf J_0$ with values in the
invertible symmetric matrices, let $m\in\Z^l$ be a primitive vector with
$m\cdot\mathsf B(\varsigma)m\ne0$ on\/ $\mathsf J_0$, and let $c>0$. The family
$V_\varsigma=c\,V^m_{G(\varsigma)}$ has the branch of positive saddles $q_\circ=0$ with\/
$\mathsf L=c$, and the loops \eqref{eq:ep-straight-loop}, taken with the time
$\sqrt c\,t$ and with the momentum multiplied by $\sqrt c$, form a loop family over\/
$\mathsf J_0$. If $l\ge2$, every point of\/
$\mathsf J_0$ has a neighbourhood in\/ $\mathsf J_0$ over which these loops are a part of
an end datum.
\end{lemma}

\begin{proof}
The first assertions follow from Lemma~\ref{lem:ep-straight} and from the remark on the
rescaling. Let $\varsigma_*\in\mathsf J_0$. The $\mathsf B(\varsigma_*)$-orthogonal
complement of $m$ has the dimension $l-1\ge1$, and the form is nondegenerate on it, because
$\langle m,m\rangle_{\mathsf B}\ne0$; so it contains a vector $w_*$ with
$\langle w_*,w_*\rangle_{\mathsf B(\varsigma_*)}\ne0$. For $\varsigma$ close to
$\varsigma_*$ the vector
\[
 f(\varsigma)=\frac{w_*-\langle w_*,m\rangle\langle m,m\rangle^{-1}\,m}
 {\bigl|\langle w_*,w_*\rangle-\langle w_*,m\rangle^2\langle m,m\rangle^{-1}\bigr|^{1/2}},
\]
where the forms are those of\/ $\mathsf B(\varsigma)$, is $\mathsf B(\varsigma)$-orthogonal to
$m$, satisfies $\langle f,f\rangle_{\mathsf B(\varsigma)}=\pm1$, and is an eigenvector of
the scalar operator $\mathsf L$. It is not proportional to $m$. Near the saddle the
positions of the loop lie on the line $\R m$, so \ref{E3e} holds.
\end{proof}

The second kind of end is the exit from an old-wall node. For a vector of signs
$s=(s_1,\dots,s_l)$ and a vector $w$ of positive \emph{weights} let
\[
 Z^s_w(q)=\sum_{j=1}^ls_j\,w_j\cos(2\pi q_j),
\]
and for a symmetric matrix $\mathsf b$ let
\begin{equation}\label{eq:ep-VB}
 \mathsf V_{\mathsf b}(q)=\sum_i\mathsf b_{ii}\cos(2\pi q_i)
 -\sum_{i<j}\mathsf b_{ij}\,\sin(2\pi q_i)\,\sin(2\pi q_j) .
\end{equation}
Thus $\mathsf V_{\diag(s)}=Z^s_{\mathbf 1}$, where $\mathbf 1=(1,\dots,1)$. For
$\kappa_w\in(0,1]$ let $w(\mu)=(\kappa_w^2+\mu(1-\kappa_w^2),1,\dots,1)$, $0\le\mu\le1$, be the
path of the weights from the weights of the wall model to $\mathbf 1$. The function
$Z^s_{w(0)}(q)$ is the potential $Z$ of \eqref{eq:wall-H} written in the angles $q=z-z_s$
measured from the point $z_s$ of Section~\ref{ss:wall-statement}.

\begin{lemma}[the end at an old wall]\label{lem:ep-end-wall}
Let $l\ge2$, a vector of signs $s$ and $\kappa_w\in(0,1]$ be given. There is
$\tau_{\mathrm e}>0$, depending only on $l$, $s$ and $\kappa_w$, such that for every
symmetric matrix $\widetilde G$ with\/ $\|\widetilde G-\diag(s)\|\le\tau_{\mathrm e}$ and\/
$\widetilde{\mathsf b}=\widetilde G^{-1}$ the following holds.
\begin{enumerate}[label=\textup{(\alph*)},leftmargin=*]
\item For every $\mu\in[0,1]$ the point $q=0$ is a saddle of the strong systems
$(\widetilde G,Z^s_{w(\mu)})$ and
$(\widetilde G,(1-\mu)Z^s_{\mathbf 1}+\mu\mathsf V_{\widetilde{\mathsf b}})$, and each of
these systems has a loop of this saddle, transverse in the level, which depends
continuously on $(\mu,\widetilde G)$ and for $\widetilde G=\diag(s)$ is the loop on which
$q_1$ increases from $0$ to $1$ and $q_j=0$, $p_j=0$ for $j\ge2$. For $\mu=1$ in the first
family and $\mu=0$ in the second one the two loops coincide.
\item For the system $(\widetilde G,\mathsf V_{\widetilde{\mathsf b}})$ the saddle is
positive, with\/ $\mathsf L=4\pi^2$, and the loop of\/ \textup{(a)} is the straight loop
\[
 q=\mathsf e_1\,\upsilon(t),\qquad p=\widetilde{\mathsf b}\,\mathsf e_1\,\dot\upsilon(t),
 \qquad\ddot\upsilon=2\pi\sin(2\pi\upsilon),
\]
where $\mathsf e_1=(1,0,\dots,0)$ and $\upsilon$ increases from $0$ to $1$.
\end{enumerate}
\end{lemma}

\begin{proof}
(a) For $\widetilde G=\diag(s)$ both families consist of the functions
$\sum_js_j(\frac12p_j^2+w_j\cos2\pi q_j)$ with weights in the compact set
$[\kappa_w^2,1]\times\{1\}^{l-1}$, and Lemma~\ref{lem:pendulum-product} gives the hyperbolic
equilibrium and the loop of the first pair, transverse in the level. The potentials of the
second family differ from $Z^s_{\mathbf 1}$ by at most
$C\|\widetilde{\mathsf b}-\diag(s)\|$ in $C^3$, and the origin is a critical point of all the
potentials in question. Hence (a) follows from Lemma~\ref{lem:loop-persist} and the
compactness of the set of the weights, as in the proof of Lemma~\ref{lem:ep-stability}.

(b) From \eqref{eq:ep-VB},
$\partial_i\mathsf V_{\mathsf b}=-2\pi\mathsf b_{ii}\sin(2\pi q_i)
-2\pi\sum_{j\ne i}\mathsf b_{ij}\cos(2\pi q_i)\sin(2\pi q_j)$. Hence
$\mathsf V_{\mathsf b}''(0)=-4\pi^2\,\mathsf b$, so
$\mathsf L=4\pi^2\,\widetilde G\widetilde{\mathsf b}=4\pi^2$, and on the first axis
\[
 \nabla\mathsf V_{\mathsf b}(\mathsf e_1\upsilon)=-2\pi\,\sin(2\pi\upsilon)\;\mathsf b\,\mathsf e_1 .
\]
Since $\widetilde G\widetilde{\mathsf b}\mathsf e_1=\mathsf e_1$, the axis is invariant, with
$\ddot\upsilon=2\pi\sin(2\pi\upsilon)$, which gives the straight loop. For $\widetilde G$
close to $\diag(s)$ it is close to the loop of the first pair, so by the uniqueness in
Lemma~\ref{lem:loop-persist} it is the loop of (a) if\/ $\tau_{\mathrm e}$ is small.
\end{proof}

In the applications the matrix of the strong system near an old-wall node is
$G=\gamma\,\widetilde G$ with a number $\gamma>0$ and the potential is $c$ times one of the
potentials of the lemma, $c>0$; this changes only the time. Along the exit from the node
the weights are first kept, then brought to $\mathbf 1$, and then the potential is replaced
by $c\,\mathsf V_{\widetilde{\mathsf b}(\varsigma)}$ with the current matrix. On the last
part the family has an end datum near every point: the saddle operator is the scalar
$4\pi^2\gamma c$, the positions of the loop lie on the line $\R\mathsf e_1$, where
$\langle\mathsf e_1,\mathsf e_1\rangle_{\mathsf B}\ne0$, and a free axis is found as in the
proof of Lemma~\ref{lem:ep-end-straight}, with $\mathsf e_1$ in place of $m$.

The third kind of end is the exit from a free turn. There the strong angles are
$q=(x,\psi)\in\T^{l-1}\times\T$, the potential is $U(x)+\varkappa^2W_e(\psi)$ up to a
positive factor \textup{(}see \eqref{eq:outer-potential}\textup{)}, and we write
\begin{equation}\label{eq:ep-turn-G}
 G=\begin{pmatrix}\mathsf G_x&\mathsf g\\ \mathsf g^t&\mathsf c\end{pmatrix},\qquad
 \mathsf d_{\psi}=\mathsf c-\mathsf g\cdot\mathsf G_x^{-1}\mathsf g ,
\end{equation}
where\/ $\mathsf G_x$ is the block of the angles $x$.

\begin{lemma}[the end at a free turn]\label{lem:ep-end-turn}
Let $l\ge2$, and let\/ $\mathfrak D$ be a set of data $(G,U,W_e)$ which is compact in the
topology of\/ $\R^{l\times l}\times C^3(\T^{l-1})\times C^3(\T)$, where $G$ is as in
\eqref{eq:ep-turn-G} with\/ $\mathsf G_x$ invertible and\/ $\mathsf d_{\psi}\ne0$, the functions
$U\in C^8(\T^{l-1})$ and $W_e\in C^8(\T)$ are bounded in $C^8$, and
\begin{enumerate}[label=\textup{(\roman*)},leftmargin=*]
\item $U(0)=0$, $\nabla U(0)=0$, and the matrix $-\mathsf G_xU''(0)$ has $l-1$ different
positive eigenvalues;
\item the function $\sign(\mathsf d_{\psi})\,W_e$ has exactly one point of absolute maximum
$\psi_e$, and it is nondegenerate.
\end{enumerate}
There are $\varkappa_2>0$, $r_0>0$ and $c_0>0$ such that for all data of\/ $\mathfrak D$ and
$0<\varkappa\le\varkappa_2$ the strong system $(G,U(x)+\varkappa^2W_e(\psi))$ has the
following properties.
\begin{enumerate}[label=\textup{(\alph*)},leftmargin=*]
\item The point $q_\circ=(0,\psi_e)$ is a positive saddle. Its operator has $l$ different
positive eigenvalues: $l-1$ of them are close to those of $-\mathsf G_xU''(0)$, and the last
one is $-\varkappa^2\,\mathsf d_{\psi}\,W_e''(\psi_e)\,(1+O(\varkappa^2))$.
\item There is a loop of this saddle, transverse in the level, on which $\psi$ increases by
one, and it depends continuously on the data and on $\varkappa$.
\item Let $f$ be an eigenvector of\/ $\mathsf L$ for one of the first $l-1$ eigenvalues,
normalized by $\langle f,f\rangle_{\mathsf B}=\pm1$. Then \ref{E3e} holds for the loop of\/
\textup{(b)} with these $r_0$ and $c_0$.
\end{enumerate}
Consequently, for a $C^\infty$ family of such data over an interval and a fixed
$\varkappa\le\varkappa_2$, the loops of\/ \textup{(b)} and a smooth choice of $f$ form an end
datum.
\end{lemma}

\begin{proof}
(a) The point is critical, and
$\mathsf L=-G\,\diag\bigl(U''(0),\varkappa^2W_e''(\psi_e)\bigr)$. For $\varkappa=0$ its
eigenvalues are those of $-\mathsf G_xU''(0)$ and a simple eigenvalue $0$, whose eigenvector
is the last basis vector\/ $\mathsf e_\psi$; an eigenvector for a nonzero eigenvalue $\mu$ is
$(v,-\mu^{-1}\mathsf g\cdot U''(0)v)$ with $-\mathsf G_xU''(0)v=\mu v$, $v\ne0$. For small
$\varkappa$ the eigenvalues stay real and different, and the product of all of them is
$\det G\cdot\det(-U''(0))\cdot(-\varkappa^2W_e''(\psi_e))$, where
$\det G=\det\mathsf G_x\cdot\mathsf d_{\psi}$; dividing by the product of the first $l-1$ eigenvalues,
which is $\det(-\mathsf G_xU''(0))(1+O(\varkappa^2))$, we obtain the last one. It is positive
by (ii). An operator with different real eigenvalues which is self-adjoint with respect to a
nondegenerate form has a basis of pairwise orthogonal, non-isotropic eigenvectors.

(b) On a lift of $x$ near the origin we use the variables
\[
 Y=\psi-\mathsf v\cdot x,\qquad P=p_x+J\,\mathsf v,\qquad J=p_\psi=\varkappa\,j,\qquad
 \mathsf v=\mathsf G_x^{-1}\mathsf g ,
\]
for which $p\cdot dq=P\cdot dx+\varkappa\,j\,dY$ and
\[
 \mathsf H_{G,V}=\tfrac12\,P\cdot\mathsf G_xP+U(x)
 +\varkappa^2\Bigl(\tfrac12\,\mathsf d_{\psi}\,j^2+W_e(Y+\mathsf v\cdot x)\Bigr).
\]
The equations are $\dot x=\mathsf G_xP$,
$\dot P=-\nabla U(x)-\varkappa^2\,W_e'(Y+\mathsf v\cdot x)\,\mathsf v$,
$\dot Y=\varkappa\,\mathsf d_{\psi}j$, $\dot j=-\varkappa\,W_e'(Y+\mathsf v\cdot x)$. This is the
situation of the proof of Lemma~\ref{lem:fast-slow}, with the following differences. For
$\varkappa=0$ the fast pairs $(x,P)$ form a general system with a hyperbolic equilibrium at
the origin, not a product of pendulums. There is one slow pair $(Y,j)$, and $\varkappa$
plays the role of $\alpha$. The shift\/ $\mathsf v\cdot x$ of the argument of $W_e$ is not
small; the coupling is small because of the factor $\varkappa^2$. As there, we multiply the
nonlinear part of\/ $\nabla U$ by a cut-off function of $(x,P)$ supported in a small ball
and replace $j$ by a bounded function of $j$ in the equations of the slow pair. The modified
system has the form \eqref{eq:nh-system} with the central variables $(Y,j)$. The derivative
of its function $R$ is bounded by a constant times the sum of $\varkappa$ and of the radius
of the ball, and for $(x,P)=0$ the hyperbolic components of $R$ are of order
$\varkappa^2$. Hence, by Theorem~\ref{thm:graph}\textup{(b)}, \textup{(c)} with $k=2$, the
modified system has an invariant graph $(x,P)=\mathsf z(Y,j)$ of class $C^2$ with
\begin{equation}\label{eq:ep-turn-graph}
 |\mathsf z|\le C\varkappa^2,\qquad\|D\mathsf z\|\le\epsilon',\qquad\|D^2\mathsf z\|\le C ,
\end{equation}
where $\epsilon'$ is small with $\varkappa$ and with the radius of the ball. On the
graph, in the time $\varkappa t$, the field is $Y'=\mathsf d_{\psi}j$,
$j'=-W_e'(Y+\mathsf v\cdot\mathsf z_x(Y,j))$; by \eqref{eq:ep-turn-graph} it is close in
$C^1$ to the field of the function $\frac12\mathsf d_{\psi}j^2+W_e(Y)$, and its first integral
$\varkappa^{-2}\mathsf H_{G,V}$, restricted to the graph, is close to this function in
$C^1$ up to a constant. By (ii) the limit function, or the opposite one, has a saddle at
$(\psi_e,0)$, and the level of the saddle consists of the saddle and of two loops, on which
$Y$ increases, respectively decreases, by one. For a system with one degree of freedom a
loop is transverse in the level, and Lemma~\ref{lem:loop-persist} gives the loop of the
inner field with increasing $Y$ for small $\varkappa$. The passage to the full system by
means of the strong fibres of the points of the graph and Lemma~\ref{lem:complementary} is
the same as in the proof of Lemma~\ref{lem:fast-slow}. The equilibrium of the inner field is
the saddle $q_\circ$, because the graph contains every equilibrium near it. The continuity
follows from the uniqueness of the graph and of the loop.

(c) On the loop of the inner field $|j|\le C\,\dist(Y,\psi_e)$, with a constant which does
not depend on $\varkappa$: near the saddle of the inner field the loop consists of two arcs
of its invariant curves, which are graphs over $Y$ with bounded slopes, and away from the
saddle both sides are bounded and bounded away from zero. Since $\mathsf z(\psi_e,0)=0$, we
get from \eqref{eq:ep-turn-graph} on the loop
\[
 |x|\le\epsilon'\bigl(|Y-\psi_e|+|j|\bigr)\le C\epsilon'\,|Y-\psi_e|,\qquad
 |\psi-\psi_e|\ge\bigl(1-C\epsilon'\bigr)\,|Y-\psi_e|
\]
as long as $Y$ is close to $\psi_e$ on the lift. Hence near the saddle the vectors
$q-q_\circ$ of the positions of the loop make an angle of order $\epsilon'$ with the line
$\R\mathsf e_\psi$. By (a) the eigenvectors of the first $l-1$ eigenvalues make angles with
this line which are bounded away from zero on $\mathfrak D$. This gives \ref{E3e} with
suitable $r_0$ and $c_0$ if $\varkappa_2$ and the radius of the ball are small. The last
assertion follows, since the eigenvalues are simple.
\end{proof}

\subsection{The connection}\label{ss:ep-connection}
For a $C^\infty$ function $\mathsf B$ of $\varsigma$ with values in the invertible symmetric
matrices let $\mathcal T_{\varsigma,\varsigma'}$ be the operator which maps $v_0$ to the
value at $\varsigma$ of the solution of
\[
 \frac{dv}{d\varsigma}=-\tfrac12\,\mathsf B^{-1}\,\frac{d\mathsf B}{d\varsigma}\,v,\qquad
 v(\varsigma')=v_0 .
\]
For two solutions,
$\frac d{d\varsigma}\langle v,w\rangle_{\mathsf B(\varsigma)}=v\cdot\mathsf B'w
-\frac12\mathsf B'v\cdot w-\frac12v\cdot\mathsf B'w=0$; thus
$\mathcal T_{\varsigma,\varsigma'}$ is an isometry of the form
$\langle\cdot,\cdot\rangle_{\mathsf B(\varsigma')}$ onto the form
$\langle\cdot,\cdot\rangle_{\mathsf B(\varsigma)}$, and it depends smoothly on both
arguments. We also use the functions
\begin{equation}\label{eq:ep-sines}
 \mathsf t(y)=\Bigl(\frac{\sin(2\pi y_1)}{2\pi},\dots,\frac{\sin(2\pi y_l)}{2\pi}\Bigr),
 \qquad y\in\R^l ,
\end{equation}
for which $\mathsf t(0)=0$, $D\mathsf t(0)=1$ and $D^2\mathsf t(0)=0$.

\begin{proposition}[connection]\label{prop:ep-connection}
Let $l\ge2$, let $G$ be a $C^\infty$ function on $[a_0,a_1]$ with values in the invertible
symmetric $l\times l$ matrices, and let $0<\epsilon<\frac1{12}(a_1-a_0)$. Let $V^-_\varsigma$,
$\varsigma\in[a_0,a_0+3\epsilon]$, and $V^+_\varsigma$,
$\varsigma\in[a_1-3\epsilon,a_1]$, be families of potentials for which the families
$(G,V^\pm)$ have branches $q^\pm_\circ$ of positive saddles and end data, with loop
families\/ $\Gamma^\pm$. There is a $C^\infty$ function $V_\varsigma(q)$ on
$[a_0,a_1]\times\T^l$ with the following properties.
\begin{enumerate}[label=\textup{(\alph*)},leftmargin=*]
\item $V_\varsigma=V^-_\varsigma$ for $\varsigma\le a_0+\epsilon$ and
$V_\varsigma=V^+_\varsigma$ for $\varsigma\ge a_1-\epsilon$.
\item The family $(G,V)$ has a branch $q_\circ$ of positive saddles, which coincides with
$q^-_\circ$ and $q^+_\circ$ on the intervals of\/ \textup{(a)}.
\item The family is covered by loops: $[a_0,a_1]$ is the union of four relatively open
intervals whose closures carry loop families, and the loop families over
$[a_0,a_0+\epsilon]$ and $[a_1-\epsilon,a_1]$ are\/ $\Gamma^-$ and\/ $\Gamma^+$.
\end{enumerate}
\end{proposition}

\begin{proof}
We write $a_k^-=a_0+k\epsilon$ and $a_k^+=a_1-k\epsilon$, and denote by $f^\pm$, $\beta_\pm$,
$\sigma_\pm$, $r_0$, $c_0$ the free axes and the constants of the two end data. The places
on $[a_0,a_1]$ used below are shown in Figure~\ref{fig:connection-axis}.

\input{figures/fig-connection-axis}

\emph{The saddles, the operators and the axes.} We choose a $C^\infty$ path $q_\circ$ in a
lift, equal to $q^-_\circ$ on $[a_0,a_3^-]$ and to a lift of $q^+_\circ$ on $[a_3^+,a_1]$.
Let $\pi_-$ be a nondecreasing $C^\infty$ function with $\pi_-(\varsigma)=\varsigma$ for
$\varsigma\le a_0+2.5\epsilon$ and $\pi_-(\varsigma)=a_0+2.75\epsilon$ for
$\varsigma\ge a_3^-$. For $\varsigma\ge a_2^-$ we put
\[
 f^-(\varsigma)=\mathcal T_{\varsigma,\pi_-(\varsigma)}\,f^-\bigl(\pi_-(\varsigma)\bigr),\qquad
 \mathsf L^\flat_-(\varsigma)=\mathcal T_{\varsigma,\pi_-(\varsigma)}\,
 \mathsf L^-\bigl(\pi_-(\varsigma)\bigr)\,\mathcal T_{\varsigma,\pi_-(\varsigma)}^{-1},
\]
where on the right $f^-$ and\/ $\mathsf L^-$ are those of the end datum. These are $C^\infty$
functions which continue the given ones from $[a_2^-,a_0+2.5\epsilon]$; the operator
$\mathsf L^\flat_-(\varsigma)$ is self-adjoint with respect to $\mathsf B(\varsigma)$ and
diagonalizable with positive eigenvalues, and
$\mathsf L^\flat_-f^-=\beta_-(\pi_-(\varsigma))f^-$,
$\langle f^-,f^-\rangle_{\mathsf B(\varsigma)}=\sigma_-$. Let $\omega_-$ be a $C^\infty$
function with values in $[0,1]$, equal to one for $\varsigma\le a_3^-$ and to zero for
$\varsigma\ge a_4^-$, and let
\[
 \mathsf L(\varsigma)=\bigl(\mathsf L^\flat_-(\varsigma)\bigr)^{\omega_-(\varsigma)}
 \qquad(a_2^-\le\varsigma\le a_4^-),
\]
the power of a diagonalizable operator with positive eigenvalues being defined on its
eigenvectors. It is given by a contour integral of the resolvent, so it is smooth, and it is
a limit of polynomials of the operator, so it is self-adjoint with respect to
$\mathsf B(\varsigma)$; it has the eigenvector $f^-(\varsigma)$ with a positive eigenvalue.
On the right end we define $f^+$, $\mathsf L^\flat_+$ and\/ $\mathsf L$ symmetrically, and we
put\/ $\mathsf L(\varsigma)=1$ for $a_4^-\le\varsigma\le a_4^+$. On the latter interval both
$f^-$ and $f^+$ are defined, by the transport from the two sides, and both are eigenvectors
of\/ $\mathsf L=1$. Let $a_m=\frac12(a_0+a_1)$. Replacing $f^+$ by $-f^+$ if necessary, we
achieve that $f^+(a_m)$ is not a positive multiple of $f^-(a_m)$, and we choose
$\epsilon_m\in(0,\epsilon)$ so small that the unit vectors of $f^-(\varsigma)$ and
$f^+(\varsigma)$ stay at a distance at least $c_m>0$ for\/
$|\varsigma-a_m|\le\epsilon_m$.

\emph{The background.} For $a_2^-\le\varsigma\le a_2^+$ let
\[
 V^{\mathrm b}_\varsigma(q)=-\tfrac12\,\mathsf t\cdot\mathsf B(\varsigma)\,
 \mathsf L(\varsigma)\,\mathsf t,\qquad\mathsf t=\mathsf t\bigl(q-q_\circ(\varsigma)\bigr),
\]
with the functions \eqref{eq:ep-sines}. This is a trigonometric polynomial in $q$ with a
fixed spectrum, it has a critical point at $q_\circ(\varsigma)$, and its Hessian there is
$-\mathsf B\mathsf L$; so $q_\circ(\varsigma)$ is a positive saddle of
$(G(\varsigma),V^{\mathrm b}_\varsigma)$ with the operator\/ $\mathsf L(\varsigma)$. Let
$\omega_2^-$ be a $C^\infty$ function equal to zero for $\varsigma\le a_2^-$ and to one
for $\varsigma\ge a_0+2.5\epsilon$, let $\omega_2^+$ be the symmetric function on the
right, and let
\[
 V^\flat_\varsigma=
 \begin{cases}
 (1-\omega_2^-)\,V^-_\varsigma+\omega_2^-\,V^{\mathrm b}_\varsigma,
 &\varsigma\le a_0+2.5\epsilon,\\
 V^{\mathrm b}_\varsigma,&a_0+2.5\epsilon\le\varsigma\le a_1-2.5\epsilon,\\
 (1-\omega_2^+)\,V^+_\varsigma+\omega_2^+\,V^{\mathrm b}_\varsigma,
 &\varsigma\ge a_1-2.5\epsilon .
 \end{cases}
\]
On the intervals where the two potentials are mixed they have the same critical point with
the same Hessian, because there\/ $\mathsf L=\mathsf L^\pm$ and $q_\circ=q^\pm_\circ$. Hence
$q_\circ$ is a branch of positive saddles of $(G,V^\flat)$ over $[a_0,a_1]$, with the operator\/
$\mathsf L(\varsigma)$, where\/ $\mathsf L=\mathsf L^\pm$ near the ends.

\emph{The insertions.} For $a_1^-\le\varsigma\le a_m+\epsilon_m$ let\/ $\Phi^-_\varsigma$ be
the insertion \eqref{eq:ep-insertion} for the saddle $q_\circ(\varsigma)$ of
$(G(\varsigma),V^\flat_\varsigma)$ along $f^-(\varsigma)$, and for
$a_m-\epsilon_m\le\varsigma\le a_1^+$ let\/ $\Phi^+_\varsigma$ be the insertion along
$f^+(\varsigma)$, with common numbers $\rho$ and $r_\chi$. We choose $r_\chi$ so small that
the cone of the support of\/ $\Phi^\pm$ is narrower than the cone of\/ \ref{E3e} of the
corresponding end datum, and that for\/ $|\varsigma-a_m|\le\epsilon_m$ the support of each
of the two insertions, in the variable $Q=(q-q_\circ)/\rho$, is at a distance at least
$c>0$ from the segment $\{uf:\ 0\le u\le2\}$ of the other one; this is possible because the
supports lie in narrow cones around the rays $\R_+f^\pm$, at distances from the origin
which are bounded from below, and the directions of the two rays are separated. Let
$\omega^\Phi_-$ be a $C^\infty$ function equal to zero for $\varsigma\le a_1^-$, to one for
$a_0+1.5\epsilon\le\varsigma\le a_m+\frac12\epsilon_m$, and to zero for
$\varsigma\ge a_m+\epsilon_m$; let $\omega^\Phi_+$ be the symmetric function, equal to one for
$a_m-\frac12\epsilon_m\le\varsigma\le a_1-1.5\epsilon$. We put
\[
 V_\varsigma=V^\flat_\varsigma+\omega^\Phi_-(\varsigma)\,\Phi^-_\varsigma
 +\omega^\Phi_+(\varsigma)\,\Phi^+_\varsigma .
\]
The insertions vanish near the saddles, so (a) and (b) hold for every $\rho$.

\emph{The loops.} Let $\rho$ be so small that the supports of the insertions lie in the
balls of radius $r_0$ around the saddles. For $\varsigma\le a_2^-$ we have
$V_\varsigma=V^-_\varsigma+\omega^\Phi_-\Phi^-_\varsigma$, and by \ref{E3e} and the choice of
$r_\chi$ the support of\/ $\Phi^-_\varsigma$ is at a positive distance from the positions of
the loop\/ $\Gamma^-(\varsigma)$ and from the saddle. Hence\/ $\Gamma^-(\varsigma)$ is a loop
of $(G(\varsigma),V_\varsigma)$ with the same equation in variations, and\/ $\Gamma^-$ is a
loop family over $[a_0,a_2^-]$. For $a_0+1.5\epsilon\le\varsigma\le a_m+\frac12\epsilon_m$
the insertion\/ $\Phi^-$ is present in full, and we apply Lemma~\ref{lem:ep-short} to the
compact set of the parameters $\pi=\varsigma$ in this interval, with the systems
$(G(\varsigma),V^\flat_\varsigma)$, the vectors $f^-(\varsigma)$, and with\/ $\Xi_\pi$ equal
to $\omega^\Phi_+(\varsigma)$ times the function\/ $\Phi^+_\varsigma$ written in the variable $Q$
and divided by $\rho^2$, which does not depend on $\rho$. For small $\rho$ we obtain a loop
family over this interval. In the same way we obtain a loop family over
$[a_m-\frac12\epsilon_m,\,a_1-1.5\epsilon]$ from the insertion\/ $\Phi^+$, and\/ $\Gamma^+$
is a loop family over $[a_2^+,a_1]$. The interiors of these four intervals, taken relative
to $[a_0,a_1]$, cover it. This proves (c).
\end{proof}

\subsection{Trigonometric polynomials}\label{ss:ep-truncation}
The function of Proposition~\ref{prop:ep-connection} is not a trigonometric polynomial,
because of the insertions. For an integer $N\ge2$ let\/ $\mathsf P_N$ be the operator which
keeps the harmonics $e^{2\pi iv\cdot q}$ of a function on $\T^l$ with $\max_i|v_i|\le N$ and
removes the others.

\begin{lemma}[truncation]\label{lem:ep-truncation}
Let $V_\varsigma(q)$ be a $C^\infty$ function on\/ $\mathsf J\times\T^l$ and $q_\circ$ a
$C^\infty$ map from\/ $\mathsf J$ to $\R^l$. Let
\[
 V^{(N)}_\varsigma=\mathsf P_NV_\varsigma+\mathsf a+\mathsf g\cdot\mathsf t
 +\tfrac12\,\mathsf t\cdot\mathsf C\,\mathsf t,\qquad
 \mathsf t=\mathsf t\bigl(q-q_\circ(\varsigma)\bigr),
\]
where $\mathsf a(\varsigma)$, $\mathsf g(\varsigma)$ and\/ $\mathsf C(\varsigma)$ are the
value, the gradient and the Hessian of $V_\varsigma-\mathsf P_NV_\varsigma$ at the point
$q_\circ(\varsigma)$. Then $V^{(N)}$ is a $C^\infty$ family of real trigonometric
polynomials with the spectrum in $\{\max_i|v_i|\le N\}$; the functions $V^{(N)}_\varsigma$
and $V_\varsigma$ have the same value, gradient and Hessian at $q_\circ(\varsigma)$; for
every $k$
\[
 \sup_\varsigma\|V^{(N)}_\varsigma-V_\varsigma\|_{C^k(\T^l)}\longrightarrow0
 \qquad(N\to\infty);
\]
and $V^{(N)}_\varsigma=V_\varsigma$ whenever $V_\varsigma$ is a trigonometric polynomial
with the spectrum in $\{\max_i|v_i|\le N\}$.
\end{lemma}

\begin{proof}
The Fourier coefficients of $V_\varsigma$ are smooth in $\varsigma$ and decrease faster than
every power of\/ $|v|$, uniformly in $\varsigma$; hence
$\mathsf P_NV_\varsigma\to V_\varsigma$ in every $C^k$, uniformly in $\varsigma$, and
$\mathsf a$, $\mathsf g$, $\mathsf C$ tend to zero. The functions $\mathsf t_i$ and their
products of two factors are trigonometric polynomials with the spectrum in
$\{\max_i|v_i|\le2\}$, and their coefficients are smooth in $\varsigma$. The equality of the
jets follows from $\mathsf t(0)=0$, $D\mathsf t(0)=1$, $D^2\mathsf t(0)=0$.
\end{proof}

We now combine the results of this section.

\begin{proposition}[potentials along a piece of an edge]\label{prop:ep-family}
In the situation of Proposition~\textup{\ref{prop:ep-connection}} suppose that
$V^-_\varsigma$ and $V^+_\varsigma$ are real trigonometric polynomials with spectra in a
finite set and with coefficients which are smooth in $\varsigma$. Then there are an integer
$N$ and a $C^\infty$ family $V_\varsigma$, $\varsigma\in[a_0,a_1]$, of real trigonometric
polynomials with the spectrum in $\{\max_i|v_i|\le N\}$ which has the properties
\textup{(a)}, \textup{(b)}, \textup{(c)} of that proposition. Moreover, there is
$\epsilon_1>0$ such that every family $(G',V')$ over $[a_0,a_1]$ with
\[
 |G'(\varsigma)-G(\varsigma)|+\|V'_\varsigma-V_\varsigma\|_{C^3(\T^l)}\le\epsilon_1
\]
has a branch of saddles and is covered by loops, with loop families over the same four
intervals.
\end{proposition}

\begin{proof}
Let $V^{\mathrm c}$ be the function of Proposition~\ref{prop:ep-connection} and let
$V=(V^{\mathrm c})^{(N)}$ be the function of Lemma~\ref{lem:ep-truncation} for the branch
$q_\circ$. For large $N$ it coincides with $V^{\mathrm c}$ on the intervals of (a), where
$V^{\mathrm c}$ is a trigonometric polynomial. By the lemma, $q_\circ$ is a branch of
positive saddles of $(G,V)$ with the same operators. By Lemma~\ref{lem:ep-stability},
applied to the four loop families of $(G,V^{\mathrm c})$, for large $N$ the family $(G,V)$
has loop families over the same four closed intervals, which over the intervals of (a) are
the given ones. The last assertion is Lemma~\ref{lem:ep-stability} again, applied to the
loop families of $(G,V)$.
\end{proof}

\begin{remark}\label{rem:ep-family}
\begin{enumerate}[label=\textup{(\arabic*)},leftmargin=*]
\item \emph{Several ends.} A piece of an edge may contain several places with prescribed
potentials: nodes, fold points, marks. The proposition is applied to each interval between
two consecutive places. A straight potential \eqref{eq:ep-straight} prescribed on an
interval serves as an end datum on both sides of it.
\item \emph{The sign and the scale.} If the Hamiltonian $\mathsf H_{G,V}$ is multiplied by a
number $c\ne0$, that is, if $(G,V)$ is replaced by $(cG,cV)$, the orbits do not change, the
velocities are multiplied by $c$ \textup{(}so for $c<0$ the orbits are described in the
opposite direction\textup{)}, and the saddle operator is multiplied by $c^2$; the saddles,
the loops and their transversality are the same, and so are the end data, after the free axis
is multiplied by $|c|^{1/2}$, because the form\/ $\mathsf B$ is divided by $c$. Thus the
results of this section apply to the
strong systems $(\mathsf K,V_s)$ of the edge charts in the form
\[
 G=\nu\,\mathsf K,\qquad V=\nu\,V_s ,
\]
where $\nu>0$ is the speed of the clock at the point of the edge: by Lemma~\ref{lem:level}(c)
the matrix $G$ is then the matrix of the form $\cQ$ on the resonance module of the edge, and
by \eqref{eq:strong-potential} the function $V$ is the sum of the harmonics of the
perturbation which are resonant along the edge, with the coefficients they have at this
point.
\item \emph{The energy.} The matrices and the potentials of the strong systems of an edge
depend smoothly on the point of the edge and on the energy. By the last assertion of the
proposition, a family constructed on the reference level has a branch of saddles and is
covered by loops on all the levels which are close to it.
\end{enumerate}
\end{remark}

\section{Four and more degrees of freedom}\label{sec:prep-higher}

Let $n\ge4$ and $l=n-2\ge2$. Now the nodes are of two kinds, the old-wall nodes and the free
turns, the edges have $l$ strong pairs, and the new part of the perturbation is first
prescribed as a smooth function along the two routes and then replaced by an analytic one.
The perturbation has the form of Part~III,
\begin{equation}\label{eq:higher-F}
 F=\lambda\,\bigl(V_0+\vartheta\,V_1+\vartheta\,R\bigr),\qquad0<\vartheta\le1 ,
\end{equation}
where $V_0$ is the old part, $V_1$ the prescribed new part, $\vartheta$ their relative
strength, and $R$ a remainder which is small in a real norm. The units of action are
$\delta=\sqrt\lambda$ at the old-wall nodes, $d=\sqrt{\lambda\vartheta}$ on the edges, and
$\varkappa\,d$ in the active system of a free turn.
The point of the construction is the order: the accuracy $\xi$ with which the remainder must
be small on the edges and at the free turns is fixed before $\vartheta$, while the accuracy
which is required at an old-wall node becomes known only after $\vartheta$, the cut and the
correction of its model, and is achieved by the exact interpolation of
Lemma~\ref{lem:two-accuracies}.

\subsection{The statement}\label{ss:higher-statement}

\begin{theorem}[preparation for $n\ge4$]\label{thm:prep-higher}
Let $n\ge4$, and let $k_0\ge18$ be an integer, the order of the real norms, which is fixed
in Parts~VI and~VII \textup{(}conditions \ref{O1} and \ref{O6}\textup{)}. The following
objects can be chosen one after another.
\begin{enumerate}[label=\textup{(\Roman*$_4$)},leftmargin=*]
\item\label{I4} \emph{The old part.} A real trigonometric polynomial $V_0\in X$, a number
$\Delta_O$, the old rows, the sets $U^\varrho$, the pads and the sets $Y'^\varrho_i$, exactly
as in Theorem~\textup{\ref{thm:prep-three}\ref{I3}}.
\item\label{II4} \emph{The data of the walls.} For every pad a vector of signs $s$ which has
the signature of the matrix $\sign(A)S$ of the pad and satisfies $s_1=1$ unless all the
signs are $-1$; numbers $0<b_-<b_+<\frac18$, which are arbitrary, and $\kappa_w\in(0,1]$,
which is arbitrary in this part and is bounded in Part~VI in terms of $l$ and $s$
\textup{(}condition \ref{O5}\textup{)}; and a number $\tau>0$, which can be taken arbitrarily
small after \ref{I4} and these data.
\item\label{III4} \emph{The routes.} Routes $\mathfrak r^1$, $\mathfrak r^2$ with the
properties \textup{(a)}--\textup{(c)} of Theorem~\textup{\ref{thm:routes}} for the sets
$Y'^\varrho_i$, the accuracy $\varepsilon=\frac14\tau$, the matrices
$\mathsf G^\varrho_i=\diag(s)$ and the windows
$\cO^\varrho_i=\{b\in\R^l:\ b_-<b_1<b_+,\ |b_\perp|<\frac14\tau\}$.
\item\label{IV4} \emph{The free turns.} For every free turn $a$: a model\/ $\mathsf H_a$ of
two active angles with its strength $\eta_a$, which can be taken arbitrarily small after the
preceding objects; a number $M_0^{\mathrm{in}}\ge1$, the number of the inner stations of the
turn, which can be taken arbitrarily large after $\eta_a$; the cut $e_a$ of the model, which
can be taken arbitrarily large after $\eta_a$ and $M_0^{\mathrm{in}}$; the correction\/
$\Psi_a$ of the model, in the class\/ $\mathcal K_a$ of the functions $\Psi$ on $\T^2$ with\/
$\|\Psi\|_{C^{k_0}}\le\eta_a$, whose spectrum can be taken arbitrarily large after $e_a$ and
whose coefficients can be taken arbitrarily small after this, outside a set of measure zero,
as in Theorem~\textup{\ref{thm:active}}; and a potential $U_a$ of the common pairs. Then a
radius $\rho_{\mathrm n}>0$, common to all the nodes of the two routes, which can be taken
arbitrarily small after the preceding objects; and then numbers
$\varkappa_a,\alpha_a\in(0,1]$, which can be taken arbitrarily small after the preceding
objects.
\item\label{V4} \emph{The new part along the routes.} A real function
\[
 V_1(\theta,p)=\sum_{k\in\mathsf S_1}v_k(p)\,e^{2\pi ik\cdot\theta}
\]
with a finite set\/ $\mathsf S_1\subset\Z^n$ and with coefficients of class $C^\infty$ on
$\R^n$ whose supports are compact subsets of $U^1\cup U^2$.
\item\label{VI4} \emph{The accuracy.} A number $\xi\in(0,1]$, which can be taken arbitrarily
small after \ref{I4}--\ref{V4}.
\item\label{VII4} \emph{The analytic new part.} A real trigonometric polynomial $V_2\in X$
with the spectrum in\/ $\mathsf S_1$ and with coefficients which are polynomials in $p$,
such that
\[
 \|V_2-V_1\|_{C^{k_0}(\T^n\times\overline D)}<\tfrac14\,\xi,\qquad
 V_2(\theta,p_i)=V_1(\theta,p_i)\quad(\theta\in\T^n)
\]
for all the old-wall nodes $p_i$ of the two routes.
\item\label{VIII4} \emph{The relative strength.} A number $\vartheta\in(0,1]$, which can be
taken arbitrarily small after \ref{I4}--\ref{VII4}.
\item\label{IX4} \emph{The cuts of the walls.} For every old-wall node $i$ a number
$e_i>0$, which can be taken arbitrarily large after \ref{I4}--\ref{VIII4}.
\item\label{X4} \emph{The corrections of the walls.} For every old-wall node $i$ a real
trigonometric polynomial\/ $\Psi_i$ on $\T^{l+1}$, whose spectrum can be taken arbitrarily
large and whose coefficients can be taken arbitrarily small after
\ref{I4}--\ref{IX4}, outside a set of measure zero. We put
\begin{equation}\label{eq:higher-B}
 B_1=\sum_i\ell_i(p)\,\sigma_i\nu_i\,\Psi_i\bigl(k_i\cdot\theta-\phi_i,\ r^i\cdot\theta\bigr),
 \qquad B_*=V_0+\vartheta\,V_2+B_1 ,
\end{equation}
where the sum is taken over the old-wall nodes, $\ell_i$ are the polynomials
\eqref{eq:prep-ell} of the set of these nodes, and the notation is that of
Section~\textup{\ref{ss:higher-walls}}.
\item\label{XI4} \emph{The sector.} A neighbourhood $O\subset O'$ of $w_*=B_*/\|B_*\|$, an
interval $\cI\ni E_*$ and a number $\bar a>0$, which can be taken arbitrarily small after
\ref{I4}--\ref{X4}.
\end{enumerate}
The normal forms involve auxiliary numbers: an integer $r$ with $1\le r\le k_0-12$, the
order of the estimates, which is fixed in advance; a number $\rho_{\mathrm e}>0$, the width
of the edge charts, which can be taken arbitrarily large after \ref{I4}--\ref{V4}; for every
free turn a distance $u_\bullet>0$, which can be taken arbitrarily small after
\ref{I4}--\ref{IV4}; and a number $M_0\ge1$, which can be taken arbitrarily large after
\ref{I4}--\ref{V4} and $\rho_{\mathrm e}$; it is used at the old-wall nodes and is different
from the numbers $M_0^{\mathrm{in}}$ of \ref{IV4}. The steps \ref{VI4}--\ref{XI4} are made
after these numbers, and the cuts of the walls satisfy \eqref{eq:higher-cut-far}. The widths
of the node charts, that is, the number $\rho$ of
Proposition~\textup{\ref{prop:higher-walls}(d)} at the old-wall nodes and the width of the
bounded part of the active system \textup{(}Proposition~\textup{\ref{prop:turn-active}(a)}%
\textup{)} at the free turns, are different numbers: they are chosen after \ref{X4}, so that
the charts contain the cycles of the models up to the cuts, and they enter only the
thresholds of \ref{XI4}.
For every such choice\/ $\|B_*-V_0\|<\Delta_O$, and every $F\in\Sect(O,\bar a)$ has the form
\eqref{eq:higher-F} with $\lambda=a/\|B_*\|$ and
\begin{equation}\label{eq:higher-R}
 R=V_2-V_1+\frac{B_1}{\vartheta}+\frac{B-B_*}{\vartheta},\qquad
 \|R\|_{C^{k_0}(\T^n\times\overline D)}<\xi .
\end{equation}
For $E\in\cI$ the system defined by $H+F$ on the level $E$ has the normal forms described in
Proposition~\textup{\ref{prop:higher-walls}} at the old-wall nodes, in
Proposition~\textup{\ref{prop:higher-turns}} at the free turns and in
Proposition~\textup{\ref{prop:higher-edges}} on the edges; the strong systems of the edges
have saddles and are covered by loops; and the charts of the old-wall nodes and of the edges
are related at the cuts as in Proposition~\textup{\ref{prop:higher-cuts}}.
\end{theorem}

\input{figures/fig-order-higher}

Figure~\ref{fig:order-higher} shows the order of the choices. As in Section~\ref{sec:prep-three}, the conditions imposed below at each step are those
which are needed for the norms and for the hypotheses of the statements of Parts~III
and~IV; the conditions needed for the dynamics are of the same kind and are added later.

\subsection{The old part, the walls and the routes}\label{ss:higher-old}
Step \ref{I4} is carried out as in Section~\ref{ss:three-old}. In step \ref{II4} the sign
vector exists because the signature of\/ $\sign(A)S$ is constant on a pad; if this matrix is
not negative definite we place a sign plus first. We require
\begin{equation}\label{eq:higher-tau}
 \tau\le\tau_w,\qquad\tau\le\tau_{\mathrm e},
\end{equation}
where $\tau_w$ is the tolerance of Theorem~\ref{thm:wall} for the data
$(l,s,b_\pm,\kappa_w)$ and $\tau_{\mathrm e}$ is the number of Lemma~\ref{lem:ep-end-wall}
for $(l,s,\kappa_w)$. Step \ref{III4} is Theorem~\ref{thm:routes}; for $n\ge4$ every pad
contains exactly one old-wall node, every free turn satisfies the node condition, and at a
fold point of a segment only the vectors of the resonance module of the segment are
resonant.

We shall use the following facts about the resonances of the vectors of the spectrum\/
$\mathsf S_0$ of $V_0$ on the routes. Every nonzero vector of\/ $\mathsf S_0$ is a multiple
of an old row. By \ref{R2} and \ref{R4} such a vector is resonant on the arcs of the routes
only at the old-wall nodes, and at an old-wall node on the wall $W_k$ only the multiples of
$k$ are resonant. No nonzero vector of\/ $\mathsf S_0$ belongs to the resonance module
$\Gamma_\Pi$ of a segment \textup{(}Remark~\ref{rem:edge-field}(1)\textup{)}. The arcs of
the segments are continued slightly beyond the free turns, as in
Remark~\ref{rem:extensions}, and to the levels $E$ close to $E_*$ by
Proposition~\ref{prop:continuation}; we denote the continued arcs by $\hat\seg(E)$. The
continuations beyond the free turns are taken so short that they meet no old wall
\textup{(}Remark~\ref{rem:extensions}; this is possible because a free turn lies on no old
wall\textup{)}. As in Section~\ref{ss:three-old}, on the
arcs $\hat\seg(E)$ with $E$ close to $E_*$ the vectors of\/ $\mathsf S_0$ are then resonant
only at the continued old-wall nodes: on the level $E_*$ the arcs meet the old walls only
at these nodes, and they cross the walls transversally \textup{(}Lemma~\ref{lem:datum}(b)\textup{)}.

\subsection{The old-wall nodes}\label{ss:higher-walls}
Let $p_i$ be an old-wall node, on the wall of the old row $k_i$ and on a segment with the
plane $\Pi$. By Theorem~\ref{thm:routes}(a) it is the node of an admissible integer datum,
with the rows $r^i=(r^i_1,\dots,r^i_l)$, which form a basis of\/ $\Gamma_\Pi$, and
$\Gamma_{p_i}=\Z k_i\oplus\Gamma_\Pi$ \textup{(}Lemma~\ref{lem:datum}\textup{)}. We use the
node chart whose first $l+1$ rows are $k_i,r^i_1,\dots,r^i_l$, with the angles
\[
 x_1=k_i\cdot\theta,\qquad z=(z_1,\dots,z_l)=r^i\cdot\theta ,
\]
the momenta $(I,J')$ and the speed $\nu_i$ of the clock. As at the end of
Section~\ref{ss:senior-pair},
\[
 \tfrac12\,J\cdot Q_*J=\tfrac{\mathsf A}2\,(I+b\cdot J')^2+\tfrac12\,J'\cdot\mathsf DJ',
 \qquad\mathsf D=d_0\,\mathsf G_0 ,
\]
where $b\in\cO_i$ is the coupling vector, $d_0>0$,
$\|\sign(\mathsf A)\mathsf G_0-\diag(s)\|<\frac14\tau$ and\/ $|\mathsf A|/d_0<\frac14\tau$.
Let $\sigma_i=\sign\mathsf A$, and let $\phi_i$ be the point of absolute maximum of the
function $\sigma_i\overline V_{k_i}(\cdot\,;p_i)$, which is unique and nondegenerate by the
extremal condition. We denote by\/ $\mathsf H_i$ the model \eqref{eq:wall-H} of a node on an
old wall with the data
\begin{equation}\label{eq:higher-wall-model}
\begin{gathered}
 A=|\mathsf A|,\qquad d=d_0,\qquad G=\sigma_i\mathsf G_0,\qquad\text{the vector }b,\qquad
 \kappa=\kappa_w,\\
 V(x)=\frac{\sigma_i}{\nu_i}\Bigl(\overline V_{k_i}(x+\phi_i;p_i)
 -\overline V_{k_i}(\phi_i;p_i)\Bigr),\qquad\eta=\vartheta,\qquad\Psi=\Psi_i ,
\end{gathered}
\end{equation}
in the angles $x=x_1-\phi_i$ and $z$. The new part of the perturbation is prescribed near
the node by
\begin{equation}\label{eq:higher-wall-V1}
 V_1(\theta,p)=\sigma_i\,\nu_i\,Z\bigl(r^i\cdot\theta\bigr)\qquad\text{for $p$ near $p_i$},
 \qquad Z(z)=\kappa_w^2\cos(2\pi z_1)+\sum_{j\ge2}\cos(2\pi z_j) .
\end{equation}

\begin{proposition}[the old-wall nodes]\label{prop:higher-walls}
Let the objects \ref{I4}--\ref{X4} be chosen, with $V_1$ satisfying
\eqref{eq:higher-wall-V1} on the tori over the old-wall nodes, and let $p_i$ be an old-wall
node.
\begin{enumerate}[label=\textup{(\alph*)},leftmargin=*]
\item The data \eqref{eq:higher-wall-model} satisfy \ref{B1}--\ref{B3} with the tolerance
$\tau$, hence with the tolerance $\tau_w$ of Theorem~\textup{\ref{thm:wall}}.
\item The model \eqref{eq:node-model} for the reference perturbation $B_*$ is, in the
indicated angles and in the momenta of the chart, and up to an additive constant,
\[
 K_*=\sigma_i\,\mathsf H_i .
\]
\item If\/ $\vartheta$ does not exceed the number $\eta_0$ of
Theorem~\textup{\ref{thm:wall}} for the data of the node, $e_i$ is at least the number $e_0$
of that theorem for $\eta=\vartheta$, and\/ $\Psi_i$ is one of the corrections admitted
there for $e_{\mathrm{cut}}=e_i$, then the conclusions of
Theorem~\textup{\ref{thm:wall}} hold for\/ $\mathsf H_i$.
\item For every $r\ge0$ and every width $\rho>0$ there are $C$ and $\lambda_0>0$, depending
on \ref{I4}--\ref{X4}, $r$ and $\rho$, such that for $\lambda\le\lambda_0$ and $E$ in the
interval of the
chart the Hamiltonian $K$ of Theorem~\textup{\ref{thm:fullnode}} satisfies, for
$|J|\le\rho$,
\[
 \|K-K_*\|_{C^r}\le C\,\bigl(\sqrt\lambda+|E-E_*|+\|w-w_*\|\bigr).
\]
\end{enumerate}
\end{proposition}

\begin{proof}
(a) We have $b_-<b_1<b_+$ and\/
$|b_\perp|+\|G-\diag(s)\|+A/d<\frac34\tau$; the function $V$ is a trigonometric polynomial
with the unique nondegenerate maximum $V(0)=0$.

(b) The kinetic part of $K_*$ is $\sigma_i$ times that of\/ $\mathsf H_i$. The potential
$\bar V_*$ is $1/\nu_i$ times the sum of the harmonics of $B_*$ which are resonant at $p_i$,
with their coefficients at $p_i$. For $V_0$ these are a constant and the old average
$\overline V_{k_i}(x_1;p_i)$, by the facts of Section~\ref{ss:higher-old}. By \ref{VII4}
and \eqref{eq:higher-wall-V1}, on the torus over $p_i$ the function $V_2$ is equal to
$\sigma_i\nu_iZ(z)$, all of whose harmonics are resonant. Finally $\ell_j(p_i)=\delta_{ij}$,
so $B_1$ is equal to $\sigma_i\nu_i\Psi_i(x_1-\phi_i,z)$ there. Hence
\[
 \bar V_*=\sigma_i\bigl(V(x)+\vartheta\,Z(z)+\Psi_i(x,z)\bigr)+\mathrm{const} .
\]

(c) follows from (a) and (b), and (d) is \eqref{eq:node-estimate} with \eqref{eq:prep-real}.
\end{proof}

The estimate (d) contains neither $\xi$ nor the norm of $B_1$: at the centre of the node
the functions $V_2$ and $B_1$ enter with their exact values, and the model is the
corrected one. The price is that the constant $C$ depends on all the objects
\ref{I4}--\ref{X4}; this is harmless, because $\lambda$, the interval of the energies and
the neighbourhood $O$ are chosen last. By Remark~\ref{rem:node-comments}(3) the sign
$\sigma_i$ is absorbed by the direction of the time, and the elimination of the senior pair
and the second scaling of Section~\ref{ss:senior-pair} bring the system to the units of
Theorem~\ref{thm:wall}; this is carried out in Part~VI.

\subsection{The free turns}\label{ss:higher-turns}
Let $p_a$ be a free turn between segments with the planes $\Pi,\Pi'$. We use a node chart as
in Section~\ref{ss:turn-setting}, with the common angles $x\in\T^{n-3}$, the active angles
$y\in\T^2$, the speed $\nu_a$ of the clock, the matrices\/ $\mathsf A_c$, $\mathsf D_c$ at
$E=E_*$, and the classes $e,e'\in\Z^2$ of the active rows, where $e$ is the class of the
senior row. Let
\[
 A_a=e\cdot\mathsf D_ce,\qquad b_a=\frac{e\cdot\mathsf D_ce'}{A_a},\qquad
 C_a=e'\cdot\mathsf D_ce',\qquad D_a=C_a-A_ab_a^2,\qquad\sigma_a=\sign A_a ;
\]
by \eqref{eq:Dc-form} and Theorem~\ref{thm:routes}(b) the node condition holds:
$0<|b_a|<\frac18$ and $C_aD_a>0$. Let $N_a$ be the index of the lattice spanned by $e,e'$ in
$\Z^2$. In step \ref{IV4} we choose:
\begin{enumerate}[label=\textup{(\roman*)},leftmargin=*]
\item the model\/ $\mathsf H_a$ of two active angles with
\[
 A=|A_a|,\qquad b=b_a,\qquad D=\sigma_aD_a,\qquad V(x)=\cos(2\pi x)-1 ,
\]
a strength $\eta_a\in(0,\eta_0]$ with $\eta_a\le1$; the class\/ $\mathcal K_a$ of the real
functions $\Psi$ of class $C^{k_0}$ on $\T^2$ with\/ $\|\Psi\|_{C^{k_0}}\le\eta_a$, and the
number $M_0^{\mathrm{in}}$, which is used in Part~VI in place of the number $M_0$ of
Lemma~\ref{lem:turn-ends}, with a width of the inner stations in place of its number $\rho$,
and which can be chosen after $\eta_a$ by Remark~\ref{rem:higher-class}; a cut $e_a\ge e_0$,
which can be taken arbitrarily large
after $\eta_a$ and $M_0^{\mathrm{in}}$; and a correction\/ $\Psi_a\in\mathcal K_a$ admitted in
Theorem~\ref{thm:active}, with coefficients so small that
Proposition~\ref{prop:ends} applies. For a polynomial with a given spectrum the condition
$\Psi_a\in\mathcal K_a$ is a bound for the coefficients. The two functions of one variable
\begin{equation}\label{eq:higher-turn-ends}
 V(\psi)+\Psi_a^{(1)}(\psi),\qquad\eta_a\cos(2\pi\psi)+\sign(D)\,\Psi_a^{(2)}(\psi)
\end{equation}
have each exactly one point of absolute maximum, which is nondegenerate, for every
$\Psi_a\in\mathcal K_a$ \textup{(}Remark~\ref{rem:higher-class}\textup{)}; here
$\Psi_a^{(1)}$ and\/ $\Psi_a^{(2)}$ are the sums of the harmonics of\/ $\Psi_a(x,z)$ which do
not depend on $z$, respectively on $x$;
\item a real trigonometric polynomial $U_a$ on $\T^{n-3}$ with $U_a(0)=0$,
$\nabla U_a(0)=0$, such that the matrix $-\mathsf A_c(E_*)\,U_a''(0)$ has $n-3$ different
positive eigenvalues;
\item the radius $\rho_{\mathrm n}$, with the following properties. The balls of radius
$3\rho_{\mathrm n}$ around the nodes of the two routes are pairwise disjoint, lie in
$U^1\cup U^2$ and contain no fold point and no end point of a route in $D_1$ or $D_2$; the
part of each arc $\hat\seg$ through a node in the ball of this node is an interval. For
each edge of the routes through a node, the ball of the node lies in the domain of a node
chart adapted to the edge, as in Section~\ref{ss:edge-node}, in which
\eqref{eq:edge-twist} and \eqref{eq:edge-divisors} hold for the finite set formed by\/
$\mathsf S_0$ and by the wave vectors of the function $W_a$; and the part of the edge in
the ball is contained in the set $\{|u|\le u_0\}$, for all the energies close to $E_*$. On
the parts of the two arcs through
a free turn in the ball, the matrix of the form $\cQ$ on the resonance module of the
segment, written as in \eqref{eq:ep-turn-G} with the block\/ $\mathsf G_x$ of the common
rows, is such that\/ $\mathsf G_x$ is invertible, the matrix $-\mathsf G_x\,U_a''(0)$ has
$n-3$ different positive eigenvalues, and\/ $\mathsf d_\psi\ne0$. On the part of the arc
through an old-wall node in the ball, the matrix $\widetilde G(\varsigma)$ of
Section~\ref{ss:higher-V1}(2) satisfies\/
$\|\widetilde G(\varsigma)-\diag(s)\|\le\tau_{\mathrm e}$. All these conditions hold for a
small $\rho_{\mathrm n}$, because they hold at the nodes with a margin; they involve only the
objects chosen before, the function $W_a$ entering through its wave vectors, which do not
depend on $\varkappa_a$. After $\rho_{\mathrm n}$ is fixed, the continuations of the arcs
beyond the free turns are shortened so that they lie in the balls of radius
$\rho_{\mathrm n}$ around the turns; this keeps the properties stated in
Section~\ref{ss:higher-old}, and for the energies close to $E_*$ the continued arcs still
contain the continued turns. Further, the node chart of the turn
\textup{(}Section~\ref{ss:turn-setting}\textup{)} is first fixed after the routes, as a
preliminary chart with a number $w_1^{(0)}$ in place of the number $w_1$ of
Lemma~\ref{lem:turn-ends}; the number $c_0$ and the numbers $C_\rho$, $M_\rho$ of that lemma,
and the number $M_0^{\mathrm{in}}$, are taken for all the points with\/
$|v_\bullet|\le w_1^{(0)}$. After $\rho_{\mathrm n}$ the domain of the chart is decreased so
that it lies in the ball of radius $\rho_{\mathrm n}$ around the turn, and the numbers $w_0$,
$w$, $w_1$ of Section~\ref{sec:freeturn} are decreased accordingly, with
$w_1\le w_1^{(0)}$. The functions $\chi$, $\mathsf h_c$, $\mathsf m_c$ of the chart are only
restricted to smaller domains, so the numbers taken before remain valid
\textup{(}Remark~\ref{rem:turn-order}(1)\textup{)};
\item the numbers $\varkappa_a$ and $\alpha_a$, with $\varkappa_a\le\varkappa_0$,
$\varkappa_a\le\varkappa_1$ and $\varkappa_a\le\varkappa_2$, where $\varkappa_0$ is the number
of Proposition~\ref{prop:turn-graph}, $\varkappa_1$ the number of
Lemma~\ref{lem:outer-saddle} for the two edges of the turn, and $\varkappa_2$ the number of
Lemma~\ref{lem:ep-end-turn} for the compact sets of the data of the two exits of the turn,
described in Section~\ref{ss:higher-V1}(1).
\end{enumerate}
We put
\begin{equation}\label{eq:higher-turn-W}
 W_a(y)=\sigma_a\Bigl(V(e\cdot y)+\eta_a\,\sign(D)\cos(2\pi\,e'\cdot y)
 +\Psi_a(e\cdot y,\,e'\cdot y)\Bigr),
\end{equation}
and the new part of the perturbation is prescribed near the node by
\begin{equation}\label{eq:higher-turn-V1}
 V_1(\theta,p)=\nu_a\,\bigl(U_a(x)+\varkappa_a^2\,W_a(y)\bigr)\qquad\text{for $p$ near $p_a$}.
\end{equation}
A function $U_a$ as in (ii) exists: if\/ $\mathsf A_c(E_*)=\mathsf O\Lambda\mathsf O^t$ with
an orthogonal\/ $\mathsf O$ and a diagonal\/ $\Lambda$, we take the symmetric matrix
$\mathsf U=-\mathsf O\Lambda^{-1}\Lambda_0\mathsf O^t$ with a diagonal matrix $\Lambda_0$ of
different positive numbers, so that $-\mathsf A_c\mathsf U=\mathsf O\Lambda_0\mathsf O^t$,
and
\[
 U_a(x)=\frac1{4\pi^2}\sum_{i\le j}c_{ij}\,\bigl(1-\cos(2\pi\,v_{ij}\cdot x)\bigr),\qquad
 v_{ii}=\mathsf e_i,\quad v_{ij}=\mathsf e_i+\mathsf e_j\ \ (i<j),
\]
where $\mathsf e_i$ are the basis vectors and the numbers $c_{ij}$ are defined by
$\sum c_{ij}\,v_{ij}\otimes v_{ij}=\mathsf U$; then $U_a''(0)=\mathsf U$.

\begin{proposition}[the free turns]\label{prop:higher-turns}
Let the objects \ref{I4}--\ref{X4} be chosen, with $V_1$ satisfying
\eqref{eq:higher-turn-V1} on the domain of the node chart of a free turn $p_a$, and let
$r_1=r+12\le k_0$.
\begin{enumerate}[label=\textup{(\alph*)},leftmargin=*]
\item In this chart the perturbation \eqref{eq:higher-F} has the form \eqref{eq:turn-F}
with the hypotheses \ref{T1}--\ref{T3}, with $U=U_a$, $W=W_a$, $\varkappa=\varkappa_a$ and
$R_0=R$; in particular\/ $\|R_0\|_{C^{r_1}}\le\xi$.
\item The limit Hamiltonian of the active system in \eqref{eq:turn-bounded} is
\[
 \mathcal K_*=\tfrac12\,j\cdot\mathsf D_c(E_*)\,j+W_a(\hat Y)
 =\sigma_a\,\mathsf H_a\bigl(e\cdot\hat Y,\ e'\cdot\hat Y,\ I_{\mathsf m},J_{\mathsf m}\bigr),
 \qquad j=I_{\mathsf m}\,e+J_{\mathsf m}\,e' ,
\]
and the torus of the angles $\hat Y$ covers the torus of the model with $N_a$ sheets, as in
Proposition~\textup{\ref{prop:three-node}(b)}. The conclusions of
Theorem~\textup{\ref{thm:active}} hold for\/ $\mathsf H_a$, and those of
Propositions~\textup{\ref{prop:lift}} and~\textup{\ref{prop:ends}} on the covering, with the
common factor $\sigma_a$.
\item Let $\varkappa_a\le\varkappa_0$ and\/ $|E-E_*|\le w$, where $\varkappa_0$ and $w$ are
the numbers of Proposition~\textup{\ref{prop:turn-graph}}. The first tolerance
\eqref{eq:turn-tolerance} holds with $\alpha=\alpha_a$ if
$C\xi\le\frac13\alpha_a\varkappa_a^2$ and
$C(d/\vartheta+d^2/\vartheta^2)\le\frac23\alpha_a\varkappa_a^2$, $d\le w^2\vartheta$,
where $C$ is the constant of \eqref{eq:turn-R1}. Then the conclusions of
Proposition~\textup{\ref{prop:turn-graph}} hold; those of
Proposition~\textup{\ref{prop:turn-active}} hold for every width $\rho$ with
$\Delta\rho\le w/6$; and those of Lemma~\textup{\ref{lem:turn-ends}} hold for every $\rho$
with $2\Delta\rho\le w/6$, with any number $M\ge M_\rho$ in place of $M_0$, at the points
$v_\bullet$ with $M\Delta\le|v_\bullet|\le w_1$.
\end{enumerate}
\end{proposition}

\begin{proof}
(a) A free turn lies on no old wall, so no nonzero vector of\/ $\mathsf S_0$ is resonant at
$p_a$, which is \ref{T1}; \ref{T2} is \eqref{eq:higher-turn-V1} and (ii); \ref{T3} is
\eqref{eq:higher-R}. (b) In the momenta $(I_{\mathsf m},J_{\mathsf m})$ the form
$\frac12j\cdot\mathsf D_cj$ is
$\frac{A_a}2(I_{\mathsf m}+b_aJ_{\mathsf m})^2+\frac{D_a}2J_{\mathsf m}^2$, and
\eqref{eq:higher-turn-W} is $\sigma_a$ times the potential of\/ $\mathsf H_a$; the hypotheses
\ref{A1}--\ref{A3} hold as in Proposition~\ref{prop:three-node}. (c) The sufficient
condition for \eqref{eq:turn-tolerance} is the remark after
Proposition~\ref{prop:turn-graph}; the other hypotheses of the three cited statements are the
ones listed, and $w_1\le w/3$.
\end{proof}

Thus at a free turn the whole corrected model, with its strength, cut and correction, is a
part of the prescribed function $V_1$, and it is fixed before $\varkappa_a$; the accuracy
which it requires from the active system is known when $\varkappa_a$ and $\alpha_a$ are
chosen, so that $C(\varkappa_a^2+\alpha_a)$ is within it
\textup{(}Remark~\ref{rem:turn-order}\textup{)}. The condition
$\varkappa_a\le\varkappa_2$ of \textup{(iv)} concerns the exits of the turn, which are
described in the next subsection; the number $\varkappa_2$ depends on the parts of the
edges on which the potential of the turn is prescribed, and this is why the radius
$\rho_{\mathrm n}$ is fixed before $\varkappa_a$. The number $M_0^{\mathrm{in}}$ is chosen
before the cut and the correction; the numbers which it has to respect do not depend on the
correction, by the following remark.

\begin{remark}[the class of the corrections]\label{rem:higher-class}
Let $\Psi\in\mathcal K_a$, and let $c_k$, $k\in\Z^2$, be its Fourier coefficients.
Integrating by parts $k_0$ times in a coordinate $x_j$ with $|k_j|=|k|_\infty$ we obtain
$|c_k|\le\eta_a\,(2\pi|k|_\infty)^{-k_0}$ for $k\ne0$. The functions $\Psi^{(1)}$,
$\Psi^{(2)}$ of\/ \textup{(i)} are formed by the coefficients $c_{(i,0)}$, respectively
$c_{(0,i)}$, $i\in\Z$; hence they differ from the constant $c_0$ in $C^2(\T)$ by at most
\[
 2\,\eta_a\,(2\pi)^{2-k_0}\,\zeta(k_0-2)<10^{-12}\,\eta_a ,
\]
because $k_0\ge18$. Since $\eta_a\le1$, the first function \eqref{eq:higher-turn-ends}
differs from $\cos(2\pi\psi)$, and the second one from $\eta_a\cos(2\pi\psi)$, by a constant
and by a function whose norm in $C^2(\T)$ is less than $10^{-12}$, respectively
$10^{-12}\eta_a$. Hence each of them has exactly one point of absolute maximum, at a distance
less than $10^{-12}$ from $\psi=0$, where its second derivative differs from $-4\pi^2$,
respectively from $-4\pi^2\eta_a$, by less than $10^{-11}$, respectively $10^{-11}\eta_a$. The
same holds for the functions of the closure\/ $\overline{\mathcal K}_a$ of\/ $\mathcal K_a$ in
$C^{k_0-1}(\T^2)$, because the Fourier coefficients are continuous in this topology; and\/
$\overline{\mathcal K}_a$ is compact, by the theorem of Arzel\`a--Ascoli. Consequently, a
quantity which depends continuously on the correction in $C^{k_0-1}$ and is positive at every
function of\/ $\overline{\mathcal K}_a$ has a positive lower bound on\/ $\mathcal K_a$, which
depends only on $\eta_a$ and on the data of the turn. This is used in Part~VI for the inner
stations of the turn \textup{(}Section~\ref{ss:nodes-turn}\textup{)}. Their strong
potentials are, up to factors which do not depend on the correction and up to constants, the
functions \eqref{eq:higher-turn-ends}, and the constants of Lemma~\ref{lem:turn-ends} depend on
the potential $W_a$ only through a bound for its norm and through these functions
\textup{(}Remark~\ref{rem:turn-order}(1)\textup{)}. Hence the numbers attached to the inner
stations, and the number $M_0^{\mathrm{in}}$, can be taken uniform on\/ $\mathcal K_a$ and
chosen after $\eta_a$, before the cut and the correction.
\end{remark}

\subsection{The new part along the routes}\label{ss:higher-V1}
We now construct the function $V_1$ of step \ref{V4}. For a segment $(\Pi,\seg)$ of a route
we fix a basis $r_1,\dots,r_l$ of\/ $\Gamma_\Pi$, the strong angles
$\psi=(r_1\cdot\theta,\dots,r_l\cdot\theta)$, and a parameter $\varsigma$ on the arc
$\hat\seg$. Let $G(\varsigma)$ be the matrix of the form $\cQ$ in this basis at the point of
the arc; it is invertible, because\/ $\Pi$ is nondegenerate along the segment. By
Remark~\ref{rem:ep-family}(2), if the harmonics of $V_1$ with wave vectors in\/ $\Gamma_\Pi$
have at the points of the arc the sum $\mathcal V_\varsigma(\psi)$, then the strong system
of the edge chart at a point of the arc is $(G(\varsigma),\mathcal V_\varsigma)$ up to the
positive factor $1/\nu$. We prescribe $\mathcal V_\varsigma$ near the following places of the
arc. If a prescription is written in strong angles which are not those of the basis fixed
for the segment, it is rewritten by the corresponding unimodular change of the angles; the
notions of Section~\ref{sec:edge-potentials} are invariant under such changes.
\begin{enumerate}[label=\textup{(\arabic*)},leftmargin=*]
\item \emph{An end which is a free turn $a$.} In the strong angles $(x,e\cdot y)$ of the
segment, where $e$ is the class of its active row, we put
\[
 \mathcal V_\varsigma=\nu_a\,\bigl(U_a(x)+\varkappa_a^2\,W_{a,e}(e\cdot y)\bigr)
\]
on the part of the arc in the ball of radius $3\rho_{\mathrm n}$ around the turn, which
contains the continuation of the arc beyond the turn \textup{(}step~\textup{(iii)}\textup{)}; here
$W_{a,e}$ is the sum of the harmonics of $W_a$ with wave vectors proportional to $e$. By
\eqref{eq:outer-potential} this is the part of \eqref{eq:higher-turn-V1} which is resonant
along the segment. The hypotheses of Lemma~\ref{lem:ep-end-turn} hold on this part, for the
functions $\nu_aU_a$ and $\nu_aW_{a,e}$: in the notation \eqref{eq:ep-turn-G}, at the node\/
$\mathsf G_x=\nu_a\mathsf A_c$ and, by Lemma~\ref{lem:outer-branch},
$\mathsf d_\psi=\nu_a\,e\cdot\mathsf D_ce$, and on the whole part the conditions on\/
$\mathsf G_x$ and\/ $\mathsf d_\psi$ hold by the choice of $\rho_{\mathrm n}$; the function
$\sign(\mathsf d_\psi)W_{a,e}$ is the first function \eqref{eq:higher-turn-ends} if $e$ is
the senior class, and for the junior class $e'$ the function
$\sign(\mathsf d_\psi)W_{a,e'}$ is the second one, because
$\sign(e'\cdot\mathsf D_ce')=\sigma_a\sign(D)$. Hence for $\varkappa_a\le\varkappa_2$ this
family has an end datum.
\item \emph{An old-wall node $i$ in the interior of the arc.} In the strong angles
$\psi=r^i\cdot\theta$ of the integer datum we put
$\mathcal V_\varsigma=\sigma_i\nu_iZ(\psi)$ on the part of the arc in the ball of radius
$\rho_{\mathrm n}$ around the node, as in \eqref{eq:higher-wall-V1}. With the angles $q=\psi-z_s$ this is
$\sigma_i\nu_iZ^s_{w(0)}(q)$. By Lemma~\ref{lem:beta}(a) the matrix of the strong system at
the node is $G=\nu_i(\mathsf D+\mathsf A\,b\otimes b)=\sigma_i\gamma\,\widetilde G$ with
$\gamma=\nu_id_0$ and
$\widetilde G=\sigma_i\mathsf G_0+(|\mathsf A|/d_0)\,b\otimes b$, so that\/
$\|\widetilde G-\diag(s)\|<\frac12\tau\le\frac12\tau_{\mathrm e}$; by the choice of
$\rho_{\mathrm n}$ we have\/ $\|\widetilde G(\varsigma)-\diag(s)\|\le\tau_{\mathrm e}$ on the
part of the arc in the ball of radius $3\rho_{\mathrm n}$, where
$\widetilde G(\varsigma)=\sigma_iG(\varsigma)/\gamma$. On each side of the node, between the
radii $\rho_{\mathrm n}$ and $3\rho_{\mathrm n}$, we bring the weights to $\mathbf 1$ and
then replace the potential by
$\sigma_i\nu_i\mathsf V_{\widetilde{\mathsf b}(\varsigma)}(q)$,
$\widetilde{\mathsf b}=\widetilde G^{-1}$, as described after
Lemma~\ref{lem:ep-end-wall}; the common sign $\sigma_i$ is immaterial by
Remark~\ref{rem:ep-family}(2). By that lemma the family has a branch of saddles $q=0$ and a
loop family over the whole part of the arc in the ball of radius $3\rho_{\mathrm n}$, and an
end datum near each of its two ends.
\item \emph{A fold point, and an end of a route.} We choose a primitive vector $m\in\Z^l$
with $m\cdot\mathsf B(\varsigma)m\ne0$ at the point and put
$\mathcal V_\varsigma=V^m_{G(\varsigma)}(\psi)$ on a short interval around it, with the
function \eqref{eq:ep-straight}. By Lemma~\ref{lem:ep-end-straight} this family has the
saddle $\psi=0$, the straight loops, and an end datum near each point. The interval around a
fold point is fixed here; the strip around the fold which is used in Part~VII, together
with the places where it is compared with the ordinary charts of the edge, is chosen
inside the part of this interval on which the family constructed below is the straight
potential.
\end{enumerate}
The intervals of \textup{(1)} and \textup{(2)} are pairwise disjoint by the choice of
$\rho_{\mathrm n}$, and those of \textup{(3)} are taken disjoint from them and from each
other. Between two consecutive ones we apply Proposition~\ref{prop:ep-family}. It uses the
prescribed families with their end data on its intervals $[a_0,a_0+3\epsilon]$ and
$[a_1-3\epsilon,a_1]$, and it changes them only on $(a_0+\epsilon,a_0+3\epsilon]$ and
$[a_1-3\epsilon,a_1-\epsilon)$. Since $\epsilon$ is arbitrary, we place the intervals
$[a_0,a_0+3\epsilon]$ and $[a_1-3\epsilon,a_1]$ as follows: near a free turn, at the outer end
of the part of the arc in the ball of radius $3\rho_{\mathrm n}$, that is, ending at the point
where the arc leaves this ball, and outside the ball of radius $\frac52\rho_{\mathrm n}$; near
an old-wall node, in the part between the radii $\rho_{\mathrm n}$ and $3\rho_{\mathrm n}$ on
which the potential is $\sigma_i\nu_i\mathsf V_{\widetilde{\mathsf b}(\varsigma)}$ and the end
data exist; near a fold point or an end of a route, at the ends of the interval of
\textup{(3)}. We
obtain for every segment a $C^\infty$ family $\mathcal V_\varsigma$ of real trigonometric
polynomials in $\psi$ with a fixed finite spectrum such that the family $(G,\mathcal V)$ over
the whole arc has a branch of saddles and is covered by loops, and such that these
properties persist under the perturbations described in the last assertion of that
proposition. Since the part of the arc in the ball of radius $3\rho_{\mathrm n}$ around a
node is an interval, the family coincides with the prescribed function \textup{(1)} at all the
points of the arc in the ball of radius $\frac52\rho_{\mathrm n}$ around a free turn, with
the prescribed functions \textup{(2)} on the part of the arc in the ball of
radius $\rho_{\mathrm n}$ around an old-wall node and on the parts where the weights are
changed, and with the straight potential on a smaller interval around a fold point or an
end of a route.

It remains to extend these functions to a neighbourhood of the routes. Let
$\rho_{\mathrm n}$ be the radius of step \ref{IV4}. For every segment we continue its arc
$\hat\seg$ slightly beyond its two end points to an open arc $\hat\seg^+$ of the edge set
of\/ $\Pi$ \textup{(}Remark~\ref{rem:extensions}\textup{)}, and we extend the family
$\mathcal V_\varsigma$ to $\hat\seg^+$ by the prescriptions \textup{(1)} and \textup{(3)},
which are given by the same formulas there. Let\/ $\mathsf T\supset\mathsf T'$ be two open
neighbourhoods of the arc $\hat\seg$ in $D$, with a smooth map $\pi:\mathsf T\to\hat\seg^+$
which is the identity on $\mathsf T\cap\hat\seg^+$, for instance the projection of a tubular
neighbourhood of\/ $\hat\seg^+$, restricted to\/ $\mathsf T$; a smooth retraction onto the
compact arc $\hat\seg$ itself does not exist. Let $\chi_{\mathsf T}$ be a smooth function
with the support in\/ $\mathsf T$ which is equal to one on\/ $\mathsf T'$. The tubes are taken
so thin that their closures lie in $U^1\cup U^2$, that the tubes of two different segments
are disjoint outside the balls of radius $\rho_{\mathrm n}$ around their common end points,
and that $\pi$ moves the points by less than $\frac12\rho_{\mathrm n}$; this is
possible, because two segments of the routes meet only at a common end point, where their
directions are different. In Section~\ref{ss:higher-turns} the chart of a free turn is
considered on a neighbourhood of the turn which lies in the ball of radius
$\rho_{\mathrm n}$. For a free turn $a$ let $\chi_a$ be a smooth function of $p$
which is equal to one on the ball of radius $\rho_{\mathrm n}$ around $p_a$ and vanishes outside the
ball of radius $2\rho_{\mathrm n}$. We put
\begin{equation}\label{eq:higher-V1}
 V_1=\sum_a\chi_a\,\nu_a\bigl(U_a(x)+\varkappa_a^2W_a(y)\bigr)
 +\Bigl(1-\sum_a\chi_a\Bigr)\sum_{\mathsf T}\chi_{\mathsf T}(p)\,
 \mathcal V_{\pi(p)}\bigl(r\cdot\theta\bigr),
\end{equation}
where the first sum is taken over the free turns, with the angles of their charts, and the
second one over the segments of both routes, each with its own basis and family. The
construction along one arc is shown schematically in Figure~\ref{fig:new-part}.

\input{figures/fig-new-part}

\begin{lemma}\label{lem:higher-V1}
The function \eqref{eq:higher-V1} is as in \ref{V4}. It satisfies
\eqref{eq:higher-wall-V1} on a neighbourhood of every old-wall node and
\eqref{eq:higher-turn-V1} on the balls of radius $\rho_{\mathrm n}$ around the free turns. For every segment, with the tubes\/
$\mathsf T'\subset\mathsf T$ and the plane\/ $\Pi$:
\begin{enumerate}[label=\textup{(\alph*)},leftmargin=*]
\item at a point $p\in\mathsf T'$ outside the balls of radius $2\rho_{\mathrm n}$ around the free
turns, all the harmonics of $V_1$ whose coefficients do not vanish identically near $p$
have wave vectors in\/ $\Gamma_\Pi$, and their sum is $\mathcal V_{\pi(p)}(r\cdot\theta)$;
\item at a point $p\in\mathsf T'$ in the ball of radius $2\rho_{\mathrm n}$ around an end $a$ of the
segment which is a free turn, the sum of the harmonics of $V_1$ with wave vectors in\/
$\Gamma_\Pi$ is $\mathcal V_{\pi(p)}(r\cdot\theta)$, and the other harmonics with
coefficients which do not vanish identically near $p$ are those of the function
$\chi_a(p)\,\nu_a\varkappa_a^2\,(W_a-W_{a,e})(y)$; their wave vectors are resonant at $p_a$
and at no other point of the arc in this ball.
\end{enumerate}
\end{lemma}

\begin{proof}
The coefficients are smooth and supported in the union of the tubes and of the balls, and
the spectrum is finite. On the part of the tube\/ $\mathsf T'$ in the ball of radius $\frac12\rho_{\mathrm n}$
around an old-wall node the functions $\chi_a$ vanish, only the tube of its segment is
present, $\chi_{\mathsf T}=1$, the point $\pi(p)$ lies in the ball of radius
$\rho_{\mathrm n}$ around the node, and there the family is the constant one of (2). In the ball of radius
$\rho_{\mathrm n}$ around a free turn $\chi_a=1$. This gives the first assertions. (a) Outside the
balls the tubes are disjoint. (b) In the ball of radius $2\rho_{\mathrm n}$ around $p_a$ and in the
tube\/ $\mathsf T'$ of one of the two segments, outside the ball of radius $\rho_{\mathrm n}$ the tube
of the other segment is absent, and
\[
 V_1=\mathcal V_{\pi(p)}+\chi_a\,\bigl(\nu_a(U_a+\varkappa_a^2W_a)-\mathcal V_{\pi(p)}\bigr)
 =\mathcal V_{\pi(p)}+\chi_a\,\nu_a\varkappa_a^2\,(W_a-W_{a,e}) ,
\]
because the point $\pi(p)$ lies in the ball of radius $\frac52\rho_{\mathrm n}$, and at these
points of the arc $\mathcal V$ is the function of (1). Inside the ball of
radius $\rho_{\mathrm n}$ the same formula holds with $\chi_a=1$. The harmonics of $W_a-W_{a,e}$ have
classes in $\Z^2$ which are not proportional to $e$; they are resonant at the node, and by
\eqref{eq:edge-twist} the weak frequency of the edge vanishes in the chart only at the node.
\end{proof}

\subsection{The edges}\label{ss:higher-edges}
Let $k_0$ be the integer of the theorem and $r\le k_0-4$. On the edges we apply
Proposition~\ref{prop:edge-field} to the decomposition \eqref{eq:higher-F}, with $R_0=R$ and
with the modification of Remark~\ref{rem:edge-field}(5): the harmonics of $V_1$ whose
coefficients vanish near the point are not removed, and they contribute nothing to
\eqref{eq:edge-kept} when $d$ is small. Accordingly $\sigma_b$ denotes below the number
\eqref{eq:sigma-b} computed for the vectors of\/ $\mathsf S_0$ and for the wave vectors of
the harmonics of $V_1$ which are present near the point. Near a node the weak action $u$ of
the edge is measured from the node, and $u_0$, $b_0$ are the numbers of
\eqref{eq:edge-twist}, \eqref{eq:edge-divisors}.

\begin{proposition}[the edges]\label{prop:higher-edges}
Let the objects \ref{I4}--\ref{V4} be chosen, and let $r\le k_0-4$ and $\rho_{\mathrm e}>0$.
There is a number $C$, depending on these data only, with the following property. Let the
objects
\ref{VI4}--\ref{X4} and the numbers $u_\bullet$, $M_0$ be chosen. There are $\lambda_0>0$ and
an interval $\cI\ni E_*$ such that for every $F$ of the form \eqref{eq:higher-F} with\/
$\|R\|_{C^{k_0}}\le\xi$ and $\lambda\le\lambda_0$, for $E\in\cI$ and for every point $p_b$ of
an arc $\hat\seg(E)$ the following holds.
\begin{enumerate}[label=\textup{(\alph*)},leftmargin=*]
\item The strong potential \eqref{eq:strong-potential} at $p_b$ is
$V_s=\mathcal V_{\pi(p_b)}/\nu(p_b)$. The strong system $(\mathsf K,V_s)$ has a saddle which
depends smoothly on the point, and the arc $\hat\seg(E)$ is covered by finitely many
intervals with loop families.
\item The conclusions of Proposition~\textup{\ref{prop:edge-field}} hold, with the width
$\rho_{\mathrm e}$, with
\[
 \|G\|_{C^r}\le C\Bigl(\xi+d\,\sigma_b+\frac d\vartheta+\frac\lambda\vartheta\Bigr),
\]
and with the shift of the momenta bounded by $C\,d\,\sigma_b$ in $C^{r+1}$, where:
\begin{enumerate}[label=\textup{(\roman*)},leftmargin=*]
\item outside the balls of radius $\rho_{\mathrm n}$ around the old-wall nodes and of radius $2\rho_{\mathrm n}$
around the free turns, $d\,\sigma_b\le C\,d/\vartheta$;
\item near an old-wall node, for $M_0\,\delta/\sqrt\vartheta\le|u_b|\le u_0$ with
$M_0\ge1/b_0$, $d\,\sigma_b\le2d/\vartheta+1/(b_0M_0)$;
\item near a free turn, for $u_\bullet\le|u_b|\le u_0$,
$d\,\sigma_b\le C\,(d/\vartheta+d/u_\bullet)$.
\end{enumerate}
\end{enumerate}
\end{proposition}

\begin{proof}
The hypothesis \ref{F1} holds for $V_0$ and $V_1$, with constants which depend on
\ref{I4}--\ref{V4} only, and \ref{F2} holds with\/ $\|R\|_{C^{r+4}}\le\xi$; the constant of
Proposition~\ref{prop:edge-field}, which bounds also the shift of the momenta, depends on
these data, on $r$, $\rho_{\mathrm e}$ and on the charts, and $C$ is taken at least as large
as this constant.

(a) No nonzero vector of\/ $\mathsf S_0$ belongs to $\Gamma_\Pi$, so the strong potential is
formed by the harmonics of $V_1$, and the formula follows from Lemma~\ref{lem:higher-V1}.
For $E=E_*$ the strong system is $1/\nu$ times the system
$(G(\varsigma),\mathcal V_\varsigma)$ of Section~\ref{ss:higher-V1}. For $E$ close to $E_*$
the point $p_b$ lies in\/ $\mathsf T'$, the matrix of the form $\cQ$ at $p_b$ is close to
$G(\pi(p_b))$, and the saddles and the loop families persist: between the special places by
the last assertion of Proposition~\ref{prop:ep-family}, and on the intervals of the special
places by Lemma~\ref{lem:ep-stability}, applied to the loop families of
Lemmas~\ref{lem:ep-end-turn}, \ref{lem:ep-end-wall} and~\ref{lem:ep-end-straight}; see
Remark~\ref{rem:ep-family}(3).

(b) The vectors of\/ $\mathsf S_0$ are resonant on the arcs only at the old-wall nodes, so
away from them their divisors are bounded away from zero and their terms in
\eqref{eq:sigma-b} are at most $C/\vartheta$. By Lemma~\ref{lem:higher-V1}(a) no other
harmonics have to be removed outside the balls around the free turns; this gives (i). Near
an old-wall node the harmonics of $V_1$ which are present are resonant along the edge, and
(ii) is Corollary~\ref{cor:edge-node} with\/ $\mathfrak d=d/\vartheta=\delta/\sqrt\vartheta$.
Near a free turn the vectors of\/ $\mathsf S_0$ are not resonant at the node, the other
harmonics of Lemma~\ref{lem:higher-V1}(b) have divisors at least $b_0|u_b|$ in absolute
value, and (iii) follows as in Corollary~\ref{cor:edge-node} with\/ $\mathfrak d=d$.
\end{proof}

The part of an edge with\/ $|u_b|<u_\bullet$ near a free turn is described by the active
system of Section~\ref{sec:freeturn}, and the part with\/
$|u_b|<M_0\delta/\sqrt\vartheta$ near an old-wall node by the chart of the node. The bound in
(b) shows the order of the choices. The admissible error of an edge chart is determined by
the strong system, hence by the objects \ref{I4}--\ref{V4}. The term $\xi$ must be within
it; this is one of the conditions on $\xi$ in step \ref{VI4}, together with those of
Proposition~\ref{prop:higher-turns}(c), and none of them involves $\vartheta$. The number
$M_0$ is chosen in the same way. The terms $d/\vartheta$ and $\lambda/\vartheta=(d/\vartheta)^2$
are small when $\lambda$ is small compared with $\vartheta$, which is achieved in the last
step. No harmonic of $R$ is removed anywhere, although some of them are resonant along
whole edges.

\subsection{The cuts of the walls}\label{ss:higher-cuts}
Let $p_i$ be an old-wall node, with the model\/ $\mathsf H_i$ and the constants of
\eqref{eq:higher-wall-model}, and let
\[
 \mathsf k=b\cdot D^{-1}b,\qquad\beta=A\,(D+A\,b\otimes b)^{-1}b,\qquad
 I_{i,\varepsilon}=\varepsilon\,\sqrt{\frac{2e_i}{A}}\,(1+A\,\mathsf k)\qquad
 (\varepsilon=\pm1),
\]
with $D=d_0\,G$; by \eqref{eq:wall-far-end} the number $I_{i,\varepsilon}$ is the approximate
value of the momentum $I$ on the cycle of the level $\mathcal E_{\mathrm{cut}}$ of the model
with the direction $\varepsilon$.

\begin{proposition}[the cuts]\label{prop:higher-cuts}
Let the objects \ref{I4}--\ref{X4} be chosen, let $p_i$ be an old-wall node and
$\varepsilon=\pm1$. Let $p_b$ be the point of the edge through the node, on the level $E$,
with the weak action $u_b=\delta\,I_{i,\varepsilon}$ measured from the node. In terms of the
angles $(x,z)$ and the momenta $(I,J')$ of the node chart, the variables
\eqref{eq:edge-variables} of the edge chart at $p_b$ with the unit $d=\delta\sqrt\vartheta$,
that is, the variables before the shift of the momenta of
Proposition~\ref{prop:edge-field}, are
\[
 \psi=z,\qquad j=\frac{I-I_{i,\varepsilon}}{\sqrt\vartheta}+\varrho_1,\qquad
 P=\frac{J'+I\,\beta}{\sqrt\vartheta}+\varrho_2 ,
\]
where on every set\/ $|I-I_{i,\varepsilon}|+|J'+I\beta|\le\rho\sqrt\vartheta$ the functions
$\varrho_1,\varrho_2$ and their derivatives of the first order with respect to $(x,z,I,J')$
are bounded by $C_i(\delta+|E-E_*|)$, with a constant $C_i$ depending on
\ref{I4}--\ref{X4} and on $\rho$. The point $p_b$ lies in the domain of
Proposition~\textup{\ref{prop:higher-edges}(b)(ii)} if $\delta|I_{i,\varepsilon}|\le u_0$,
which is a condition on $\lambda$, and
\begin{equation}\label{eq:higher-cut-far}
 \sqrt\vartheta\;|I_{i,\varepsilon}|\ge M_0+1 ;
\end{equation}
then the shift of the momenta of the edge chart at $p_b$ is bounded in $C^{r+1}$ by
\begin{equation}\label{eq:higher-cut-shift}
 \frac C{\sqrt\vartheta}\Bigl(2\delta+\frac1{b_0\,|I_{i,\varepsilon}|}\Bigr),
\end{equation}
where $C$ is the constant of Proposition~\textup{\ref{prop:higher-edges}}.
\end{proposition}

\begin{proof}
The node chart of Section~\ref{ss:higher-walls} becomes a chart adapted to the plane of
the edge after the first row is moved to the place of the weak angle, and by
Lemma~\ref{lem:beta}(a) the vector $\beta$ of Section~\ref{ss:edge-node} is the vector
written above; it does not change when the kinetic part is multiplied by $\sigma_i$. The
momenta of the model differ from the actions measured from the centre in the unit
$\delta$ by the shift $\delta\,\partial_xU_*(x,t)$ of \eqref{eq:node-variables}, which is
$O(\delta)$ with its derivatives with respect to the angles; its derivative with respect to
the time $s=\delta t$ of the node chart is not small, and this is why only the derivatives
with respect to the phase variables are estimated. The formulas
follow from Lemma~\ref{lem:node-edge} with $I_w=I$, $I_s=J'$, $I_b=I_{i,\varepsilon}$ and
$\delta/d=1/\sqrt\vartheta$; the remainder is bounded as stated, because $\vartheta$ and
$I_{i,\varepsilon}$ are fixed. Finally, at $p_b$ we have $|u_b|=\delta|I_{i,\varepsilon}|$,
and by the proof of Corollary~\ref{cor:edge-node} with
$\mathfrak d=d/\vartheta=\delta/\sqrt\vartheta$, used in
Proposition~\ref{prop:higher-edges}(b)(ii),
$d\sigma_b\le\max\bigl(2\delta/\sqrt\vartheta,\,1/(b_0\sqrt\vartheta|I_{i,\varepsilon}|)\bigr)$;
the shift of the momenta is bounded by $Cd\sigma_b$.
\end{proof}

By \eqref{eq:wall-far-end}, on the cycle of the level $\mathcal E_{\mathrm{cut}}$ the
quantities $I-I_{i,\varepsilon}$ and $J'+I\beta$ are bounded by $c_1/\sqrt{e_i}$ and $z-z_s$
by $c_1/e_i$, with their derivatives along the cycle. Hence in the variables
\eqref{eq:edge-variables} at $p_b$, for $e_i\ge1$, the cycle satisfies
$|j|+|P|+|\psi-z_s|\le3c_1/\sqrt{\vartheta e_i}+2C_i(\delta+|E-E_*|)$, where $\psi=z_s$ is the
saddle of the strong system. In the variables after the shift of the momenta, in which the
stations of Part~VI are taken, this bound increases by at most twice
\eqref{eq:higher-cut-shift}. The part of \eqref{eq:higher-cut-shift} which does not contain
$\delta$ is
\[
 \frac C{b_0\sqrt\vartheta\,|I_{i,\varepsilon}|}
 =\frac{C\sqrt A}{\sqrt2\,b_0\,|1+A\mathsf k|}\cdot\frac1{\sqrt{\vartheta e_i}} ;
\]
it does not tend to zero with $\delta$ and is of the order of the deviations at the far end.
These bounds and \eqref{eq:higher-cut-far} are conditions of the form ``$e_i$ is large after
$\vartheta$'', as in step \ref{IX4}: the cut lies at $|u_b|$ of order $\delta\sqrt{e_i}$, far
beyond $M_0\delta/\sqrt\vartheta$, and still at a distance from the node which tends to zero
with $\delta$.

\subsection{Proof of Theorem~\ref{thm:prep-higher}}\label{ss:higher-proof}
Steps \ref{I4}--\ref{III4} were described in Section~\ref{ss:higher-old}, step \ref{IV4} in
Section~\ref{ss:higher-turns} and step \ref{V4} in Section~\ref{ss:higher-V1}. In
step \ref{VI4} we take $\xi$ so small that the conditions of
Proposition~\ref{prop:higher-turns}(c) which concern $\xi$ hold at all the free turns. Step
\ref{VII4} is Lemma~\ref{lem:two-accuracies} with $\delta=\frac14\xi$, applied to $V_1$ and
to the set of the old-wall nodes, which are different points of $\overline D$; if there are
no old-wall nodes, no interpolation is made. The function $V_2$ belongs to $X$, and its norm
is now a fixed number. In step \ref{VIII4} we require
\[
 \vartheta\,\|V_2\|<\tfrac13\,\Delta_O\qquad\text{and}\qquad\vartheta\le\eta_0
\]
for the numbers $\eta_0$ of Theorem~\ref{thm:wall} for the data of all the old-wall nodes;
these numbers depend on \ref{I4}--\ref{III4} only. In step \ref{IX4} we take $e_i$ at least
the number $e_0$ of that theorem for $\eta=\vartheta$, and so large that
\eqref{eq:higher-cut-far} holds. In step \ref{X4} the spectrum
of\/ $\Psi_i$ contains the set\/ $\mathsf S_\Psi$ of that theorem for the cut $e_i$; the
function $B_1$ depends linearly on the coefficients of the polynomials\/ $\Psi_i$, and by
\eqref{eq:prep-interp-norm} and \eqref{eq:real-norms} for small coefficients
\[
 \|B_1\|<\tfrac13\,\Delta_O,\qquad
 \|B_1\|_{C^{k_0}(\T^n\times\overline D)}<\tfrac14\,\vartheta\,\xi ,
\]
the coefficients are below the numbers $\varrho_\Psi$, and the exceptional sets have measure
zero, as in Section~\ref{ss:three-end}. Then\/
$\|B_*-V_0\|\le\vartheta\|V_2\|+\|B_1\|<\Delta_O$, so $w_*\in O'$. In step \ref{XI4} we take $O$
so small that $O\subset O'$ and that, by \eqref{eq:prep-real},
\[
 \frac{\|B-B_*\|_{C^{k_0}(\T^n\times\overline D)}}{\vartheta}
 \le\frac{C_{k_0,\sigma}\,\|B_*\|\,\|w-w_*\|}{\vartheta}<\tfrac14\,\xi\qquad(w\in O).
\]
Since $F=\lambda B$ and $B=V_0+\vartheta V_1+\vartheta R$ with the function $R$ of
\eqref{eq:higher-R}, we obtain \eqref{eq:higher-F}, and\/
$\|R\|_{C^{k_0}}<\frac14\xi+\frac14\xi+\frac14\xi$. After step \ref{X4} the cuts and the
corrected models of all the nodes are known, and the widths of the node charts are chosen so
that the charts contain the cycles of the models up to the cuts. Finally $\cI$ and $\bar a$
are taken so small that the thresholds of
Propositions~\ref{prop:higher-walls}--\ref{prop:higher-edges}, for the auxiliary numbers
and, at the nodes, for these widths, and of Proposition~\ref{prop:continuation} are
respected, and that the remaining conditions of Proposition~\ref{prop:higher-turns}(c), which
bound $|E-E_*|$, $d/\vartheta=\sqrt{\lambda/\vartheta}$ and $\Delta=\varkappa_ad$, hold. The
assertions of the theorem are those of the four propositions. \qed

\begin{remark}\label{rem:higher-comments}
\begin{enumerate}[label=\textup{(\arabic*)},leftmargin=*]
\item \emph{Two accuracies.} The remainder $R$ contains the difference $V_2-V_1$, whose size
$\frac14\xi$ is fixed before $\vartheta$ and is not small compared with the quantities which
are chosen later: the strength $\eta=\vartheta$ of the wall models, the splittings of their
invariant manifolds at the cuts, the sizes of their corrections. On the edges and at the
free turns this is harmless, because there the admissible error is known before
$\vartheta$. At an old-wall node the function $V_2-V_1$ vanishes on the torus over the
node, the model is exact, and the error of Proposition~\ref{prop:higher-walls}(d) is small
with $\lambda$, with the interval of the energies and with the neighbourhood $O$, however
strict the tolerance of the node is. Therefore the approximation of step \ref{VII4} is never
repeated.
\item \emph{The energy.} All the charts are centred at the points of the current level, and
no estimate contains the quotient of\/ $|E-E_*|$ by a unit of action. Hence the interval
$\cI$ is fixed before $\bar a$ and keeps a positive length when the amplitude tends to zero;
compare Remark~\ref{rem:frozen-centre}.
\item \emph{The number of charts.} The edges are covered by charts whose number grows as
$d\to0$. The bounds of Proposition~\ref{prop:higher-edges} are uniform with respect to the
point of the edge, so no minimum over a growing family is taken.
\item \emph{What is not asserted.} As in Remark~\ref{rem:three-scope}, the theorem describes
the system in the charts and asserts nothing about its orbits. The folds are not treated
separately in this part: at a fold point the potential is the straight one of
Section~\ref{ss:higher-V1}(3), the vectors of\/ $\mathsf S_0$ are not resonant there, and
Proposition~\ref{prop:higher-edges}(b)(i) holds across the fold, where the twist of the edge
vanishes. The analysis of the folds, which requires in addition the removal of the
harmonics of the final representative $B_*$ in a narrower strip, is the subject of
Part~VII.
\end{enumerate}
\end{remark}

\part{Dynamics along a route}\label{part:dynamics}

\section{Cycles, links and chains: the results of Part~VI}\label{sec:dyn-setting}

In Part~V we have chosen, in every open set of directions, a sector of perturbations for
which the system has prescribed normal forms in charts along two routes. In this part we
study the dynamics in these charts. The result is a \emph{chain}: a finite sequence of
hyperbolic periodic orbits of the perturbed system on one energy level, each of which is
joined to the next one by a transverse heteroclinic orbit, leading from one end of a route
to the other. A chain is shadowed by an orbit; this gives the transfer required in
condition \ref{C2}, for the routes which do not cross folds, and reduces the general case to
the passage through a fold, which is the subject of Part~VII.

The periodic orbits of the chains are found by a variational method on invariant annuli of
the return maps, and so are the heteroclinic orbits. A variational argument gives the
\emph{existence} of an intersection of invariant manifolds and nothing about its
transversality. The transversality, as well as the uniqueness and the hyperbolicity of the
minimizing periodic orbits, is taken from a list of \emph{exclusions}: properties of the
level which are assumed in this part. In Part~VIII it is shown that the pairs $(F,E)$ for
which these properties fail on both routes lie in the shadows of countably many exclusion
charts. Thus all the results of this part are
conditional, and their constants are not uniform: they depend on the perturbation and on
the energy, and no estimate of the time of the transfer is obtained.

\subsection{The levels}\label{ss:dyn-level}
Throughout this part $n\ge3$, $H\in\fH$, $L=(D_1,D_2)\in\cL(H)$, $E_*$ is the reference
energy, $\mathfrak r^1$, $\mathfrak r^2$ are the routes of Theorem~\ref{thm:routes} in the
sets $U^1$, $U^2$, and $\Sect(O,\bar a)$, $\cI$ are the sector and the interval of energies
of Theorem~\ref{thm:prep-three} for $n=3$ and of Theorem~\ref{thm:prep-higher} for $n\ge4$.
The conditions which the present part adds to the steps of these theorems are collected in
Section~\ref{ss:dyn-order}. For $F\in\Sect(O,\bar a)$ and $E\in\cI$ let
\[
 \Lambda_{F,E}=\bigl\{(\theta,p)\in\T^n\times D:\ H(p)+F(\theta,p)=E\bigr\},
\]
and let $\phi^t$ be the flow of the Hamiltonian $H+F$. The form
$\lambda=p\cdot d\theta$ is the \emph{action form}.

For $\varrho=1,2$ we fix an open set\/ $\mathcal U^\varrho$ with
$|\mathfrak r^\varrho|\subset\mathcal U^\varrho$ and
$\overline{\mathcal U^\varrho}\subset U^\varrho$ such that $\nabla H\ne0$ on
$\overline{\mathcal U^\varrho}$; this is possible, because the routes lie on a regular
level of $H$. After decreasing $\bar a$ and $\cI$, for all $F$ and $E$ in question the
set
\[
 \Reg^\varrho=\Reg^\varrho_{F,E}=\Lambda_{F,E}\cap\bigl(\T^n\times\mathcal U^\varrho\bigr)
\]
is a hypersurface of class $C^\infty$ in $\T^n\times\mathcal U^\varrho$, to which the
Hamiltonian vector field is tangent and on which it has no zeros, and the continued routes
of Proposition~\ref{prop:continuation} lie in $\mathcal U^\varrho$. We call
$\Reg^\varrho$ the \emph{regular domain} of the route $\mathfrak r^\varrho$ on the level.
The two regular domains lie over disjoint sets of actions. All the objects constructed in
this part for the route $\mathfrak r^\varrho$ lie in $\Reg^\varrho$.

\subsection{Cycles, links and chains}\label{ss:dyn-chains}
The following definitions refer to an open subset\/ $\Reg$ of a level $\Lambda_{F,E}$ on
which the vector field has no zeros. The flow is not complete in $\Reg$, and all the
notions take this into account.

\begin{definition}\label{def:dyn-cycle}
A \emph{cycle} in $\Reg$ is a periodic orbit of $\phi^t$ contained in $\Reg$. Its
\emph{multipliers} are the eigenvalues of the derivative of the return map of a local
section of the flow in $\Lambda_{F,E}$ at a point of the cycle; there are $2n-2$ of them,
counted with multiplicities. The cycle is \emph{hyperbolic} if none of them lies on the
unit circle. The \emph{action} of a cycle $\gamma$ is
\[
 \mathcal A(\gamma)=\oint_\gamma p\cdot d\theta ,
\]
where $\gamma$ is described once in the direction of the flow.
\end{definition}

The return map of a local section is symplectic with respect to the restriction of
$dp\wedge d\theta$. Hence the stable and the unstable subspace of a hyperbolic cycle at its
point both have the dimension $n-1$.

\begin{definition}\label{def:dyn-link}
Let $\gamma,\gamma_1,\gamma_2$ be hyperbolic cycles in $\Reg$.
\begin{enumerate}[label=\textup{(\alph*)},leftmargin=*]
\item $W^s_{\Reg}(\gamma)$ is the set of the points $x\in\Reg$ such that $\phi^t(x)$ is
defined and belongs to $\Reg$ for all $t\ge0$ and $\dist(\phi^t(x),\gamma)\to0$ as
$t\to+\infty$. The set $W^u_{\Reg}(\gamma)$ is defined in the same way with $t\le0$ and
$t\to-\infty$.
\item A \emph{link} from $\gamma_1$ to $\gamma_2$ in $\Reg$ is a point of
$W^u_{\Reg}(\gamma_1)\cap W^s_{\Reg}(\gamma_2)$ at which these two sets are transverse in
$\Lambda_{F,E}$ \textup{(}Lemma~\ref{lem:ch-local}\textup{)}.
\item The ordered pair $(\gamma_1,\gamma_2)$ is a \emph{transfer pair in $\Reg$} if for
every $y\in W^s_{\Reg}(\gamma_1)$ and every neighbourhood\/ $\mathcal V$ of $y$ in
$\Lambda_{F,E}$ the set\/ $\mathcal V\cap W^s_{\Reg}(\gamma_2)$ is not empty.
\item A \emph{chain} in $\Reg$ is a finite sequence $\gamma_0,\dots,\gamma_N$ of hyperbolic
cycles in $\Reg$ such that every pair $(\gamma_{i-1},\gamma_i)$ is a transfer pair in
$\Reg$.
\end{enumerate}
\end{definition}

Near each of its points the set $W^s_{\Reg}(\gamma)$ contains a piece of a submanifold of
class $C^1$ and of dimension $n$, and the transversality in (b) is that of these pieces
and of the analogous pieces of $W^u_{\Reg}(\gamma_1)$; the precise statement is
Lemma~\ref{lem:ch-local}. A pair $(\gamma,\gamma)$ is a transfer pair, and so is a pair
joined by a link \textup{(}Proposition~\ref{prop:ch-link}\textup{)}. The notion of a
transfer pair is more general than that of a link: it is in this form that the passage
through a fold is obtained in Part~VII, where no heteroclinic orbit across the fold is
constructed. The reason for these definitions is the following fact, proved in
Section~\ref{sec:chains}.

\begin{theorem}[a chain gives an orbit]\label{thm:dyn-orbit}
Let $\gamma_0,\dots,\gamma_N$ be a chain in $\Reg$, and let\/
$\mathcal V_0,\dots,\mathcal V_N$ be open subsets of\/ $\Lambda_{F,E}$ such that\/
$\mathcal V_i$ meets $\gamma_i$. Then there are a point $x\in\mathcal V_0$ and times
$0=t_0<t_1<\dots<t_N$ such that $\phi^t(x)\in\Reg$ for $0\le t\le t_N$ and
$\phi^{t_i}(x)\in\mathcal V_i$ for all $i$.
\end{theorem}

\input{figures/fig-chain}

This is Theorem~\ref{thm:ch-orbit}; a chain and the orbit are shown in
Figure~\ref{fig:chain}. In particular, if $\gamma_0\subset\T^n\times D_1$ and
$\gamma_N\subset\T^n\times D_2$, then $(F,E)$ belongs to the transfer set $\cT_L$ of
Definition~\ref{def:transfer}. Section~\ref{sec:chains} is applied with the set of the
regular points of the level, at which $\nabla(H+F)\ne0$, in the role of its manifold
$\Lambda$. This set is a regular energy level of class $C^\infty$ and an open subset of\/
$\Lambda_{F,E}$ which contains $\Reg$. Hence the neighbourhoods of its points in it are the
neighbourhoods in $\Lambda_{F,E}$ which it contains, and every neighbourhood in
$\Lambda_{F,E}$ of such a point contains one of them; so the notions of
Definitions~\ref{def:dyn-cycle}, \ref{def:dyn-link} and Theorem~\ref{thm:dyn-orbit} are
those of Section~\ref{ss:ch-setting} and of Theorem~\ref{thm:ch-orbit}.

\subsection{The exclusions for periodic orbits}\label{ss:dyn-periodic}
The first group of exclusions concerns the cycles of the level and their invariant
manifolds, and it is formulated without any auxiliary construction.

\begin{definition}\label{def:dyn-periodic}
An open set\/ $\Reg\subset\Lambda_{F,E}$ satisfies the \emph{periodic exclusions} if:
\begin{enumerate}[label=\textup{(Pe\arabic*)},leftmargin=*]
\item\label{Pe1} no multiplier of a cycle in $\Reg$ is a root of unity;
\item\label{Pe2} if $\gamma\ne\gamma'$ are cycles in $\Reg$ and $k,k'$ are positive
integers, then $k\,\mathcal A(\gamma)\ne k'\,\mathcal A(\gamma')$;
\item\label{Pe3} if $\gamma_1,\gamma_2$ are hyperbolic cycles in $\Reg$, equal or not, then
every point of\/ $W^u_{\Reg}(\gamma_1)\cap W^s_{\Reg}(\gamma_2)$ is a link from $\gamma_1$ to
$\gamma_2$.
\end{enumerate}
\end{definition}

The labels \ref{Pe1}--\ref{Pe3} distinguish these conditions from the hypotheses
\ref{P1}--\ref{P3} of Theorem~\ref{thm:hyp}. They enter the arguments of this part as
follows. The periodic orbits of the twist map of an invariant annulus which are found by
the variational method minimize the sum $W_{m,q}$ of the generating function over the
periodic sequences of their type \textup{(}Section~\ref{sec:twist}\textup{)}; up to a
constant which depends only on the type, this sum is a fixed nonzero multiple of the
action of the corresponding cycle \textup{(}Lemma~\ref{lem:ring-action}\textup{)}, so that
the cycle minimizes or maximizes the action among the cycles of its type which come from
the annulus. By \ref{Pe1} such a minimizing orbit is nondegenerate, hence hyperbolic
\textup{(}Proposition~\ref{prop:tw-hyperbolic}\textup{)}. By \ref{Pe2} such a
minimizing orbit with a given rotation number is unique, and two minimizing orbits found
in two different charts coincide \textup{(}Section~\ref{sec:common}\textup{)}; here the
integers $k,k'$ are equal to one, and the general form of the condition is the one which
is reduced to route charts in Part~VIII \textup{(}Proposition~\ref{prop:pv-P2}\textup{)}.
By \ref{Pe3} every heteroclinic orbit between two different cycles which is
found by the variational method is a link. The exclusions of the other two groups concern
the intersections of the invariant manifolds of invariant annuli; they are stated in
Sections~\ref{sec:words} and~\ref{sec:passage}, where these objects are defined:
conditions \ref{K1}, \ref{K2} on the \emph{return words} and conditions
\ref{M1}--\ref{M4} on the \emph{meeting surfaces}.

\subsection{The results}\label{ss:dyn-results}
The periodic orbits which serve as the vertices of the chains are the following ones. Near
a point of an edge of a route which is neither close to a node nor to a fold, the edge
chart of Section~\ref{sec:edges} has an invariant graph over the weak pair, and the map of
one turn of the clock restricted to this graph is an exact twist map of an annulus
\textup{(}Section~\ref{sec:ring}\textup{)}. Its variational theory
\textup{(}Section~\ref{sec:twist}\textup{)} associates with every number $c$, the
\emph{class}, a rotation number $\rot(c)$, which is a continuous nondecreasing function.
Under the periodic exclusions, for the classes which lie well inside an invariant ring of
the twist map \textup{(}Proposition~\ref{prop:ring-classes}\textup{)}, a rational value is
taken on an interval with nonempty interior, a \emph{plateau}, and for an interior class of
a plateau the minimizing periodic orbit is unique and hyperbolic. It is a cycle of the
level, the \emph{anchor} of the class. A point of an edge with its chart is called a
\emph{station}, and the anchors of the classes of a fixed interval are the \emph{anchors
of the station}; the precise definitions are given in Section~\ref{ss:edges-stations}. The
main result of this part is Theorem~\ref{thm:nodes-chains}. It asserts that for the
perturbations and the energies in question the following holds for each of the two
routes: \emph{if the level has no violations along the route, then any anchor of any
station is joined to any anchor of any other station by a chain in the regular domain of
the route, provided that the part of the route between the two stations contains no fold
point and that, outside the neighbourhoods of the nodes, the twist on this part is at
least the twist bound $b_0$ of condition~\ref{O2}.} The chains exist in both directions.
The violations are the failures of the periodic exclusions in the regular domain, of the
conditions \ref{K1}, \ref{K2}, \ref{M1}--\ref{M4} for finitely many passages through the
loops of the strong systems of the edges and of the strips and through the homoclinic
orbits of the families of cycles of the models, and of the conditions \ref{K1}, \ref{K2},
in a local form, for finitely many arrows, which join the twist charts of two families of
cycles of a model along a connection \textup{(}Section~\ref{ss:models-arrow}\textup{)}.
These passages and arrows form a \emph{system of passages}; it is not unique, and the
result holds for every system which is admissible for the two stations
\textup{(}Definition~\ref{def:nodes-system}\textup{)}.

On every route a \emph{first} and a \emph{last station} are fixed
\textup{(}Section~\ref{ss:nodes-chains}\textup{)}: the point of the first station lies on
the first segment of the route, in $D_1$, the point of the last station lies on the last
segment, in $D_2$, both at a positive distance from the boundaries of these balls, and
neither of them is a fold point \textup{(}see also condition \ref{O7} of
Section~\ref{ss:fo-order}\textup{)}. For a route without fold points a system of passages
is \emph{admissible for the route} if it is admissible for these two stations; for a route
with fold points the notion is completed in Section~\ref{ss:fo-exclusions}. The anchors of
a station lie over a small neighbourhood of its point. Together with
Theorem~\ref{thm:dyn-orbit} this gives condition \ref{C2} for the routes without folds:

\begin{theorem}[one orbit]\label{thm:dyn-main}
Let $n\ge3$, and let the choices of Theorem~\ref{thm:prep-three}, respectively of
Theorem~\ref{thm:prep-higher}, be made with the additional conditions of
Section~\ref{ss:dyn-order}. Let $F\in\Sect(O,\bar a)$, $E\in\cI$ and $\varrho\in\{1,2\}$.
Suppose that the route $\mathfrak r^\varrho$ contains no fold points and that, for some
system of passages which is admissible for the route, that is, for its first and its last
station \textup{(}Definition~\ref{def:nodes-system}\textup{)}, the level $\Lambda_{F,E}$
has no violations along $\mathfrak r^\varrho$. Then there is an orbit of the Hamiltonian
$H+F$ on the level $\Lambda_{F,E}$ which lies in $\Reg^\varrho$ and passes from
$\T^n\times D_1$ to $\T^n\times D_2$. In particular $(F,E)\in\cT_L$.
\end{theorem}

For a route with fold points \textup{(}Figure~\ref{fig:route-map}\textup{)} Theorem~\ref{thm:nodes-chains} provides the chains along the
parts of the route between the first station and the first fold, between two consecutive
folds and between the last fold and the last station, up to the \emph{outer stations} of
the folds, which lie at a fixed distance from the fold points
\textup{(}Section~\ref{ss:fo-exclusions}\textup{)}. Closer to a fold the twist may be
smaller than $b_0$; there the chains are given by the results of
Section~\ref{sec:dyn-edges} with a smaller twist bound
\textup{(}Lemma~\ref{lem:fo-near}\textup{)}. Then
Theorem~\ref{thm:dyn-orbit} reduces condition \ref{C2} to the following statement about
each fold point, which is proved in Part~VII for the energies of the sets $M_F$: there are
stations on the two sides of the fold, near it, and anchors $\gamma_P$,
$\gamma_Q$ of these stations such that
$(\gamma_P,\gamma_Q)$ is a transfer pair in the regular domain
\textup{(}Theorem~\ref{thm:fo-transfer}\textup{)}.

\input{figures/fig-route-map}

The theorem is proved in Section~\ref{sec:dyn-nodes}. The sections of this part are
organized as follows. Sections~\ref{sec:twist}--\ref{sec:words} contain three independent
tools: the variational theory of a twist map given by a generating function; the
inclination lemma and the proof of Theorem~\ref{thm:dyn-orbit}; and the topological
properties of the correspondences between the points of an invariant circle which are
induced by homoclinic orbits. In Section~\ref{sec:ring} we construct the invariant annuli
of the return maps, both along the edges and near the families of periodic orbits of the
models of Part~IV, and relate their generating functions to the action form. In
Section~\ref{sec:passage} we prove that the anchors of close classes of one annulus are
joined by links; this is the step in which an orbit leaves the annulus along a homoclinic
loop and returns to it. Section~\ref{sec:common} shows that the anchors found in two
overlapping charts coincide. The last three sections apply these results: to the edges of
the routes, to the families of periodic orbits, the connections and the strips of the
models, and to the nodes.

\subsection{The order of the choices}\label{ss:dyn-order}
The statements of Parts~III and~IV contain tolerances: an estimate of a chart is useful
when its error is below a threshold which is determined by the model of the chart. This
part fixes these thresholds. Each of them is a condition of the form allowed in
Theorems~\ref{thm:prep-three} and~\ref{thm:prep-higher}: a parameter of a step is small, or
large, after the objects of the preceding steps. We list the conditions here; the places
where they are used are indicated in the sections which follow. Some thresholds depend on
numbers which no step of the preparation prescribes, such as the radii and the constants of
the twist charts \textup{(}conditions \ref{O12}, \ref{O13} of
Section~\ref{ss:vi-order}\textup{)}; for each of them we say after which objects it is
fixed.
\begin{enumerate}[label=\textup{(O\arabic*)},leftmargin=*]
\item\label{O1} \emph{Smoothness.} The order of the real norms is $k_0=k_{\mathrm K}+40$,
where $k_{\mathrm K}$ is the order of smoothness in Theorem~\ref{thm:ring-kam}; the charts of
Part~III are used with $r=k_{\mathrm K}+12$, and with $r=k_{\mathrm K}+17$ where a second
elimination follows the first one, that is, for $n\ge4$ at the old-wall nodes and at the
free turns.
\item\label{O2} \emph{Edges.} The twist bound of the stations is the number $b_0>0$ of
Section~\ref{ss:edges-stations}. It is fixed after the routes and before the strengths: it
is the minimum of the twist, computed in each of the finitely many clock charts which cover
the continued arcs, over the parts of these arcs which lie outside fixed neighbourhoods of
the fold points, for the energies of a compact interval\/ $\cI_u\ni E_*$
\textup{(}condition \ref{O7} of Section~\ref{ss:fo-order}; on a route without folds these
parts are the whole continued arcs\textup{)}. The width $\rho_{\mathrm e}$ of the edge
charts is the number of Section~\ref{ss:edges-chart}: the loops of the strong systems of
the edges lie in the set\/ $|P|\le\frac12\rho_{\mathrm e}$. For $n\ge4$ it is determined by
the steps \ref{I4}--\ref{V4}. For $n=3$ it is fixed after the step \ref{III3}, before the
strengths: the strengths are at most one \textup{(}step \ref{IV3}\textup{)}, so the loops
of the pendulums \eqref{eq:three-Vs} lie in a bounded set which is known after \ref{III3}.
This width is not the width of the node charts \textup{(}see \ref{O3}\textup{)}.

For every type of edge chart of Propositions~\ref{prop:three-edges}
and~\ref{prop:higher-edges} the error of the chart is below the \emph{final accuracy}
$\xi_{\mathrm e}'$ of the stations: the threshold of Corollary~\ref{cor:edges-passage},
decreased as Propositions~\ref{prop:edges-neighbours} and~\ref{prop:edges-clock} and, for
the senior edge of a free turn with $n=3$, Proposition~\ref{prop:nodes-senior} require. It
depends only on $b_0$, on the clock charts which cover the arcs, on the strong systems of
the edges with their loops and on the numbers of their twist charts \textup{(}the radius
$\rho_1$ of \ref{O12}, which is $\frac17$ for $n=3$, and the constants $C_f$, $r_f$ of
\ref{O13}\textup{)}, and,
in the case of Proposition~\ref{prop:nodes-senior}, on the radius of the tube of the strip
of the turn; it is fixed as soon as these objects are known.

For $n=3$ the accuracy is taken row by row. For every row $\kappa$ the numbers
$\xi_{\mathrm e}(\kappa)$ and $\xi_{\mathrm e}'(\kappa)$ of
Proposition~\ref{prop:edges-chart} and Corollary~\ref{cor:edges-passage}, the latter
decreased as above to the final accuracy of the row, and the radius
$\rho_{\mathrm t}(\kappa)$ of the tubes are taken for the compact family of the strong
systems of the arcs of the row $\kappa$; the error of an edge chart on an arc of the row
$\kappa$ is below $\xi_{\mathrm e}'(\kappa)$, and a station on such an arc has the accuracy
$\xi_{\mathrm e}'(\kappa)$. These strong systems are the pendulums \eqref{eq:three-Vs} with
the strength $t_\kappa$, and, as explained in \ref{O3}, the strip of a free turn is
determined by the data of its senior row; so the numbers of the row $\kappa$ are determined
by the objects \ref{I3}--\ref{III3}, by $\rho_{\mathrm e}$, $b_0$, the clock charts and
$t_\kappa$, and they are fixed right after $t_\kappa$. The constant $C_0$ of
Proposition~\ref{prop:three-edges} depends only on \ref{I3}--\ref{III3}, $r$ and
$\rho_{\mathrm e}$, uniformly for all the strengths in $(0,1]$. Hence the condition consists
of upper bounds of the admissible kind:
\begin{itemize}[leftmargin=*]
\item at a free turn $a$ with the senior row $h_a$ and the junior row $l_a$, the number
$C_0\,t_{l_a}$ is at most a third of $\xi_{\mathrm e}'(h_a)$
\textup{(}Proposition~\ref{prop:three-edges}\,(c)\textup{)}; this bounds the strength of the
junior row in terms of \ref{I3}--\ref{III3}, $\rho_{\mathrm e}$ and the strengths of the
senior rows, as foreseen in the step \ref{IV3};
\item the number $1/M_0$ is bounded in terms of the accuracies $\xi_{\mathrm e}'(l_a)$ of the
junior rows of the nodes \textup{(}Proposition~\ref{prop:three-edges}\,(d)\textup{)}, and the
radius $\rho_F$ in terms of the strengths and of the accuracies
\textup{(}Proposition~\ref{prop:three-edges}\,(b)\textup{)};
\item the norm of the corrections\/ $\mathsf W$ is bounded in the step \ref{VI3}, and the
sector and $\lambda$ in the last step.
\end{itemize}
For $n\ge4$ one accuracy serves all the edges, because no error of an edge chart contains
the strength of another row. The condition bounds the number $1/M_0$ of
Proposition~\ref{prop:higher-edges}\,(b)(ii), the accuracy $\xi$ before the relative
strength $\vartheta$, and then $\lambda/\vartheta$ in the last step, which makes small also
the term $d/u_\bullet$ of the outer charts of the free turns. For the outer stations of a
free turn the thresholds depend on $\varkappa_a$, and the accuracy $\xi$ is chosen after
$\varkappa_a$, as in Remark~\ref{rem:turn-order}. The inner stations of a free turn
\textup{(}Section~\ref{ss:nodes-turn}\textup{)} are twist charts of the active system,
whose strong potentials on the two edges contain the resonant parts of the correction\/
$\Psi_a$. Their thresholds, the radius of their tubes and the constants of
Lemma~\ref{lem:turn-ends} are taken uniform over the class of the corrections with\/
$\|\Psi\|_{C^{k_0}}\le\eta_a$ which are admitted in the step \ref{IV4}, and they are fixed
in this step right after the strength $\eta_a$; for the senior inner station this includes
the condition which the strip of the turn imposes
\textup{(}Proposition~\ref{prop:nodes-turn}\,(a), as in
Proposition~\ref{prop:nodes-senior}\textup{)}. The condition then bounds the number
$1/M_0^{\mathrm{in}}$ of the inner stations, which plays the role of the number $M_0$ of
Lemma~\ref{lem:turn-ends}, in terms of the strength: the shift of the momenta of that
lemma, of size at most $C/M_0^{\mathrm{in}}$, is a part of the error of the inner charts.
This number is chosen in the step \ref{IV4} after the strength and before the cut, and the
correction is then chosen in the class.
\item\label{O3} \emph{Nodes.} For every node the error of the normal form of
Theorem~\ref{thm:fullnode}, and for a free turn with $n\ge4$ the errors of
Section~\ref{sec:freeturn}, are below the thresholds of
Section~\ref{sec:dyn-nodes}, which depend on the corrected model of the node. Most of these
are conditions on the last step of the preparation: on $\bar a$, $\cI$ and $O$, and for the
free turns with $n\ge4$ also on $\varkappa_a$, $\alpha_a$ and $\xi$. The width of a node
chart, which must contain the cycles of the model up to the cut and the strip, is chosen
after the corrected models of the nodes, that is, after the step \ref{VI3}, respectively
after the step \ref{X4} \textup{(}as in Theorem~\ref{thm:prep-higher}; at a free turn it may
also be fixed right after the correction of its model in the step \ref{IV4}\textup{)}; it is
not the width $\rho_{\mathrm e}$ of the edge charts, and it enters only the bound for
$\lambda$ in the last step.

Some of the thresholds concern earlier steps. The strip along the old saddle of a node
\textup{(}Section~\ref{ss:nodes-saddle}\textup{)} is a twist chart whose strong system
does not depend on the strength of the junior row: for the model of two active angles it
is the pendulum of the senior pair, and for the wall model it is the system of the
pendulums $z_j$, $j\ge2$, of the restricted chart which is obtained by the elimination of
the senior pair. The numbers of the strip, namely the radius $\rho_1=\frac17$ of
\ref{O12}, the constants $C_f$, $r_f$, the threshold of Proposition~\ref{prop:models-strip}
and the radius of its tube, are fixed as soon as this system is known: for $n=3$ right
after the strength of the senior row, or after the routes if this row is old; for a free
turn with $n\ge4$ at the beginning of the step \ref{IV4}, from the numbers $A$, $b$, $D$,
the potential $V$ and the index $N$ of the model; for an old-wall node with $n\ge4$ in the
step \ref{II4}, as described in \ref{O5}. Then the strength of the junior row is bounded in
terms of these numbers: the strength and the norm of the correction are below the
threshold of the strip, and the strength is so small that the cycles of the saddle family
near $C_s^\pm$ lie in the tube of the strip
\textup{(}Proposition~\ref{prop:nodes-saddle}\textup{)}. This is an upper bound of the kind
allowed in the step \ref{IV3} for $n=3$, where the correction is bounded later, in the step
\ref{VI3}, and in the step \ref{IV4} for the free turns with $n\ge4$, where the bound\/
$\|\Psi_a\|_{C^{k_0}}\le\eta_a$ reduces it to a bound for $\eta_a$. At an old-wall node with
$n\ge4$ the strength is the relative strength $\vartheta$ of the step \ref{VIII4}, and the
bound concerns the term $O(\vartheta)$ of the strip and of Lemma~\ref{lem:models-tube};
moreover the correction and the error of the node chart are bounded by the square of the
strength \textup{(}step \ref{X4} and the last step\textup{)}.
\item\label{O4} \emph{Cuts.} The cut of every node is so far that the ring of the cut lies
in the domain of the edge chart of the corresponding station
\textup{(}Section~\ref{ss:nodes-cuts}\textup{)}. For $n=3$ this is the condition
\eqref{eq:three-cut-far}, $N_a|I_{a,\varepsilon}|\ge M_0+1$, which puts the point of the station
into the zone (d) of Proposition~\ref{prop:three-edges}, together with the lower bound
\eqref{eq:nodes-cut} for $e_a$; for the old-wall nodes with $n\ge4$ it is the condition
\eqref{eq:higher-cut-far} together with the corresponding lower bound for $e_i$ after
$\vartheta$. The left-hand side of \eqref{eq:nodes-cut} contains two terms: the distance of
the cycle of the cut from the circle of the saddle of the strong system of the edge, given
by the estimates of the far end in the model theorem, and the shift of the momenta
\textup{(}Lemma~\ref{lem:frozen}\textup{)} by which the edge chart at the point of the
station removes the senior harmonics. This shift is not small with $d$ and\/ $|E-E_*|$: it
is of order $e_a^{-1/2}$ for $n=3$ and of order $(\vartheta e_i)^{-1/2}$ at the old-wall
nodes with $n\ge4$, like the deviation of the cycle. Both terms decrease as the cut grows,
and the radius $\rho_{\mathrm t}$ of the tubes of the station \textup{(}for $n=3$ the radius
$\rho_{\mathrm t}(l_a)$ of the junior row\textup{)} is known before the cut; so these
conditions are lower bounds for the cut in terms of earlier objects, of the kind allowed in
the steps \ref{V3} and \ref{IX4}. At a free turn with $n\ge4$ the same two conditions are
imposed on the model of two active angles, for the inner station of the junior edge at the
cut: $N_a|I_{a,\varepsilon}|\ge M_0^{\mathrm{in}}+1$, and the analogue of \eqref{eq:nodes-cut}
with the radius of the tubes of the inner stations and with the shift of
Lemma~\ref{lem:turn-ends}, which is at most of order $1/(N_a|I_{a,\varepsilon}|)$ there,
with a constant which depends on the correction only through a bound for its norm
\textup{(}Proposition~\ref{prop:nodes-turn}\textup{)}. They are lower bounds for $e_a$ in the step \ref{IV4},
after the strength, the class of the admitted corrections and the number
$M_0^{\mathrm{in}}$.
\item\label{O5} \emph{The wide strips.} For $n\ge4$ the strip along the old saddle of the
wall model is a twist chart over an interval of the weak momentum whose length depends on
$b_\pm$ and $\kappa_w$, while its thresholds do not depend on this length
\textup{(}Proposition~\ref{prop:models-strip}\textup{)}. In the step \ref{II4}, right after
the signs $s$, the numbers of this strip are fixed: the radius $\rho_1=\frac17$ of its
twist chart, as in \ref{O12}, the radius of the tube and the constants $C_f$,
$r_f$ of Proposition~\ref{prop:ring-normal}, the threshold $\xi_5^{\mathrm w}$ of
Proposition~\ref{prop:models-strip}, and the threshold of Lemma~\ref{lem:models-tube} for
the set which is used in Proposition~\ref{prop:nodes-saddle}. They are taken uniform for the
matrices $G$ of the wall model with\/ $\|G-\diag(s)\|\le\tau_0$, where $\tau_0>0$ depends
on $l$ and $s$ only: the loops of the strong system persist and depend continuously on $G$
\textup{(}Lemma~\ref{lem:loop-persist}\textup{)}, and Theorem~\ref{thm:hyp} admits a
deviation of the linear part \textup{(}Section~\ref{ss:nodes-saddle}\textup{)}. Then the
weight $\kappa_w$ of the old walls is so small that the term with $\kappa_w^2$ of the strip
is below a third of the smaller of the last two thresholds, and then the tolerance
$\tau\le\tau_0$ is so small, depending on $l$, $s$, $b_\pm$ and $\kappa_w$, that the term
with $\tau$ is below a third of it \textup{(}Section~\ref{ss:nodes-saddle}\textup{)}. This is
the order of the step \ref{II4}: the signs, the number $\tau_0$ and the numbers of the
strip, the numbers $b_\pm$, the weight $\kappa_w$, and then $\tau$. The term $O(\vartheta)$
of the strip is bounded by \ref{O3}.
\end{enumerate}
None of these conditions restricts the choices of the preceding steps, and none of them
involves a lower bound for the amplitude $a$ of the perturbation. The order of all the
choices, together with the conditions of Parts~VII and~VIII, is summarized in
Section~\ref{ss:fin-order}.

\section{Twist maps of an annulus: classes, plateaux and anchors}\label{sec:twist}

This section contains the variational theory of an exact twist map of the annulus defined by a
generating function of a special form; it is applied later to the return maps on invariant
rings. The results are those of Aubry--Mather theory and of the discrete weak KAM theory
\cite{Mather91,Bangert88,Fathi08}. We prove them from the elementary properties of the
generating function, because we need explicit constants and some statements in a form which
is not available in the literature. Only the generating function enters; nothing in this
section refers to the Hamiltonian systems of the other parts.

Accordingly the notation of this section is local. In particular $F$ is the lift of the
twist map and not the perturbation, $L$ is the step function and not a pair of balls, $K$
is a constant of semiconcavity and not a Hamiltonian, and $\theta(x,p)$, $\lambda(x,p)$
are functions on the cylinder, unrelated to the angles and to the action form. The twist
bounds $\mathsf t_\pm$ are here the bounds of $\ell''$. When the results are applied to the
step of a twist chart in Section~\ref{sec:ring}, the twist bounds $\mathsf t_\pm$ of that
section are the bounds of\/ $\mathsf h''$, and the bounds of $\ell''$ are $1/\mathsf t_+$
and $1/\mathsf t_-$ \textup{(}Lemma~\ref{lem:ring-gf}\textup{)}.

\subsection{The setting and the global step}\label{ss:tw-step}

Throughout the section the following data are fixed: a step $d\in(0,1]$, a shift
$\Omega\in\R$, a constant $C_L\in\R$, twist bounds $0<\mathsf t_-\le\mathsf t_+$, a function
$\ell\in C^2(\R)$ with $\mathsf t_-\le\ell''\le\mathsf t_+$, and a function
$\mathsf r\in C^2(\R^2)$ with $\mathsf r(x+1,v)=\mathsf r(x,v)$, bounded together with its
derivatives of orders one and two, such that
\begin{equation}\label{eq:tw-small}
 \sup_{\R^2}\bigl(|\mathsf r_{vv}|+|\mathsf r_{xv}|\bigr)\le\mathsf t_-/2 .
\end{equation}
The \emph{step function} is
\begin{equation}\label{eq:tw-L}
 L(x,y)=C_L+d\bigl[\ell(v)+\mathsf r(x,v)\bigr],\qquad v=v(x,y)=\frac{y-x-\Omega}{d},
 \qquad(x,y)\in\R^2 .
\end{equation}
For a sequence $(x_i)$ we write $v_i=(x_{i+1}-x_i-\Omega)/d$. We put
\[
 \eta_{\mathsf r}=\sup|\mathsf r|,\qquad
 \eta'_{\mathsf r}=\sup\bigl(|\mathsf r_v|+d\,|\mathsf r_x|\bigr),
\]
and we use the three constants
\begin{equation}\label{eq:tw-RBK}
 R=\frac1d\Bigl(\frac{\mathsf t_++4d^2\eta_{\mathsf r}}{\mathsf t_-}\Bigr)^{1/2},\qquad
 B=\mathsf t_+R+\eta'_{\mathsf r},\qquad
 K=\frac{\mathsf t_++\mathsf t_-}{d}+2\sup|\mathsf r_{xv}|+\sup|\mathsf r_{xx}| .
\end{equation}
They depend only on $d$, $\mathsf t_\pm$, $\eta_{\mathsf r}$, $\eta'_{\mathsf r}$ and the
bounds of $\mathsf r_{xv}$ and $\mathsf r_{xx}$. By the \emph{data} we mean
$d,\Omega,C_L,\mathsf t_\pm,\ell,
\mathsf r$; every constant below is a function of the data, and of a bound for $|c|$ where a
class $c$ is involved. The step $d$ is fixed and no uniformity as $d\to0$ is claimed, except in
the explicit inequalities of Propositions~\ref{prop:tw-apriori}, \ref{prop:tw-local}
and~\ref{prop:tw-order}\,\textup{(d)}.

A \emph{class} is a number $c\in\R$. We put $L_c(x,y)=L(x,y)-c(y-x)$, define $v_c$ by
$\ell'(v_c)=c$ \textup{(}$\ell'$ is an increasing diffeomorphism of\/ $\R$ onto $\R$, since
$\ell''\ge\mathsf t_->0$\textup{)}, and put $a_c=C_L-c\Omega+d(\ell(v_c)-cv_c)$. Since
$y-x=\Omega+dv$, we have $L_c(x,y)=a_c+d[\ell(v)-cv-\ell(v_c)+cv_c+\mathsf r(x,v)]$, and
$\ell(v)-cv-\ell(v_c)+cv_c=\int_{v_c}^v(\ell'(s)-\ell'(v_c))\,ds$ lies between
$\mathsf t_-(v-v_c)^2/2$ and $\mathsf t_+(v-v_c)^2/2$. Hence
\begin{equation}\label{eq:tw-quad}
 a_c-d\eta_{\mathsf r}+\tfrac12d\,\mathsf t_-(v-v_c)^2\;\le\;L_c(x,y)\;\le\;
 a_c+d\eta_{\mathsf r}+\tfrac12d\,\mathsf t_+(v-v_c)^2 .
\end{equation}
The partial derivatives of $L$ are
\begin{equation}\label{eq:tw-deriv}
\begin{gathered}
 L_x=-\ell'(v)-\mathsf r_v+d\,\mathsf r_x,\qquad L_y=\ell'(v)+\mathsf r_v,\qquad
 -dL_{xy}=\ell''(v)+\mathsf r_{vv}-d\,\mathsf r_{xv},\\
 L_{yy}=\frac{\ell''(v)+\mathsf r_{vv}}{d},\qquad
 L_{xx}=\frac{\ell''(v)+\mathsf r_{vv}}{d}-2\mathsf r_{xv}+d\,\mathsf r_{xx},
\end{gathered}
\end{equation}
where $\mathsf r$ and its derivatives are taken at $(x,v)$. By \eqref{eq:tw-small} and
$d\le1$ we get $|L_{xx}|\le K$ and $|L_{yy}|\le K$ on $\R^2$.

\begin{lemma}[the global step]\label{lem:tw-step}
\begin{enumerate}[label=\textup{(\alph*)},leftmargin=*]
\item $L(x+1,y+1)=L(x,y)$ and $\mathsf t_-/2\le-dL_{xy}\le\mathsf t_++\mathsf t_-/2$ on $\R^2$.
\item The equations $p=-L_x(x,y)$, $p'=L_y(x,y)$ define a $C^1$ diffeomorphism
$F:(x,p)\mapsto(y,p')$ of\/ $\R^2$ with $F(x+1,p)=F(x,p)+(1,0)$; explicitly
$p=\ell'(v)+\mathsf r_v-d\,\mathsf r_x$, $p'=\ell'(v)+\mathsf r_v$. The function
$y=y(x,p)$ is of class $C^1$ and $\partial y/\partial p>0$. The map $F$ is the lift of a
diffeomorphism $f$ of\/ $\T\times\R$; $\det DF\equiv1$, so $f$ preserves $dp\wedge dx$;
$F^*(p\,dx)-p\,dx=d\bigl(L(x,y(x,p))\bigr)$; and $|p'-p|\le d\sup|\mathsf r_x|$, so that $f$
maps each end of the cylinder to itself.
\item $L(x,y)\ge C_L+d\bigl(\mathsf t_-v^2/4-C_0\bigr)$ with
$C_0=\eta_{\mathsf r}+\ell'(0)^2/\mathsf t_--\ell(0)$.
\end{enumerate}
\end{lemma}

\begin{proof}
(a) The shift $(x,y)\mapsto(x+1,y+1)$ does not change $v$, and $\mathsf r$ is $1$-periodic in
$x$. The bounds for $-dL_{xy}$ follow from \eqref{eq:tw-deriv}, $\mathsf t_-\le\ell''\le
\mathsf t_+$, $d\le1$ and \eqref{eq:tw-small}.

(b) The formulas for $p,p'$ are \eqref{eq:tw-deriv}. Fix $x$ and put
$P(x,v)=\ell'(v)+\mathsf r_v(x,v)-d\,\mathsf r_x(x,v)$. This function is $C^1$ and
$\partial_vP=\ell''+\mathsf r_{vv}-d\,\mathsf r_{xv}\ge\mathsf t_-/2$; hence $v\mapsto P(x,v)$
is an increasing $C^1$ diffeomorphism of $\R$ onto $\R$. Let $V(x,p)$ be the solution of
$P(x,V)=p$; by the implicit function theorem $V$ is $C^1$. Then $y(x,p)=x+\Omega+dV(x,p)$,
$\partial y/\partial p=d/\partial_vP>0$, and $F(x,p)=(y(x,p),\ell'(V)+\mathsf r_v(x,V))$ is a
$C^1$ map. In the same way, for fixed $y$ the function
$v\mapsto\ell'(v)+\mathsf r_v(y-\Omega-dv,v)$ has derivative
$\ell''+\mathsf r_{vv}-d\,\mathsf r_{xv}\ge\mathsf t_-/2$; so for given $(y,p')$ there is
exactly one $x$ with $L_y(x,y)=p'$, it depends on $(y,p')$ in a $C^1$ way, and $F$ is a
bijection with a $C^1$ inverse. The relation $F(x+1,p)=F(x,p)+(1,0)$ follows from (a), so $F$
is the lift of a diffeomorphism $f$ of $\T\times\R$.

Differentiating $p=-L_x(x,y)$ and $p'=L_y(x,y)$ we get $dp=-L_{xx}dx-L_{xy}dy$ and
$dp'=L_{xy}dx+L_{yy}dy$, whence
\[
 \frac{\partial y}{\partial x}=-\frac{L_{xx}}{L_{xy}},\quad
 \frac{\partial y}{\partial p}=-\frac1{L_{xy}},\quad
 \frac{\partial p'}{\partial x}=L_{xy}-\frac{L_{xx}L_{yy}}{L_{xy}},\quad
 \frac{\partial p'}{\partial p}=-\frac{L_{yy}}{L_{xy}},
\]
and $\det DF=L_{xx}L_{yy}/L_{xy}^2-(-1/L_{xy})(L_{xy}-L_{xx}L_{yy}/L_{xy})=1$. Since $F$
preserves the orientation and has Jacobian one, $f$ preserves $dp\wedge dx$. The function
$(x,p)\mapsto L(x,y(x,p))$ is $C^1$ and its differential is
$L_x\,dx+L_y\,dy=-p\,dx+p'\,dy=F^*(p\,dx)-p\,dx$. Finally
$p'-p=d\,\mathsf r_x(x,v)$.

(c) By Taylor's formula $\ell(v)\ge\ell(0)+\ell'(0)v+\mathsf t_-v^2/2$, and
$|\ell'(0)v|\le\mathsf t_-v^2/4+\ell'(0)^2/\mathsf t_-$. Together with
$\mathsf r\ge-\eta_{\mathsf r}$ this gives the bound.
\end{proof}

A continuous $1$-periodic function $h:\R\to\R$ has an \emph{invariant graph} if its graph
$\Gamma_h=\{(x,h(x))\}$ satisfies $F(\Gamma_h)=\Gamma_h$.

\begin{lemma}[invariant graphs]\label{lem:tw-regions}
Let $h$ be continuous and $1$-periodic with invariant graph.
\begin{enumerate}[label=\textup{(\alph*)},leftmargin=*]
\item Each of the sets $\{p>h(x)\}$, $\{p<h(x)\}$, $\{p\ge h(x)\}$, $\{p\le h(x)\}$ is
mapped onto itself by $F$.
\item The map $g_h(x)=y(x,h(x))$ is an increasing homeomorphism of\/ $\R$ with
$g_h(x+1)=g_h(x)+1$, and $F(x,h(x))=(g_h(x),h(g_h(x)))$.
\end{enumerate}
\end{lemma}

\begin{proof}
(b) The projection $(x,h(x))\mapsto x$ is a homeomorphism of $\Gamma_h$ onto $\R$, and $F$
restricts to a homeomorphism of $\Gamma_h$; hence $g_h$ is a homeomorphism of $\R$, and the
second formula holds because $F(x,h(x))\in\Gamma_h$. By Lemma~\ref{lem:tw-step}\,(b) and the
periodicity of $h$, $g_h(x+1)=g_h(x)+1$. A homeomorphism of $\R$ is strictly monotone, and a
decreasing one cannot satisfy $g_h(1)=g_h(0)+1$.

(a) The sets $U_+=\{p>h(x)\}$ and $U_-=\{p<h(x)\}$ are open, disjoint, connected (the map
$(x,p)\mapsto(x,p-h(x))$ is a homeomorphism of $\R^2$ taking them to half-planes), and
$\R^2\setminus\Gamma_h=U_+\cup U_-$. The set $F(U_+)$ is connected and disjoint from
$\Gamma_h$, so it lies in $U_+$ or in $U_-$. The point $z=(0,\max h+d\sup|\mathsf r_x|+1)$
lies in $U_+$, and by Lemma~\ref{lem:tw-step}\,(b) the momentum of $F(z)$ exceeds $\max h$;
so $F(U_+)\subset U_+$. The same argument for $F^{-1}$ (whose momentum changes also by at
most $d\sup|\mathsf r_x|$) gives $F^{-1}(U_+)\subset U_+$, so $F(U_+)=U_+$. The set $U_-$ is
treated in the same way, and the closed sets are $U_\pm\cup\Gamma_h$.
\end{proof}

\subsection{Calibrated solutions}\label{ss:tw-solutions}

Let $\mathcal U_c=\{U\in C(\R):U(x+1)=U(x)+c\}$. For $U\in\mathcal U_c$ the function
$u=U-cx$ is continuous and $1$-periodic, and
$U(y)-U(x)-L(x,y)=u(y)-u(x)-L_c(x,y)$. A function $U:\R\to\R$ is \emph{$K$-semiconcave} if
for every $y$ there is $a\in\R$ with $U(z)\le U(y)+a(z-y)+K(z-y)^2/2$ for all $z$; it is
\emph{$K$-semiconvex} if $-U$ is $K$-semiconcave.

\begin{lemma}\label{lem:tw-lip}
Let $\phi:\R\to\R$ and $B',K'\ge0$ satisfy $\phi(z)-\phi(y)\le B'|z-y|+K'|z-y|^2$ for all
$y,z$. Then $\phi$ is $B'$-Lipschitz.
\end{lemma}

\begin{proof}
Let $y<z$, $h=z-y$, $n\ge1$, and $y_k=y+kh/n$. Applying the hypothesis to the pairs
$(y_k,y_{k+1})$ and summing, $\phi(z)-\phi(y)\le B'h+K'h^2/n$; let $n\to\infty$. The same
argument with the pairs $(y_{k+1},y_k)$ bounds $\phi(y)-\phi(z)$.
\end{proof}

\begin{lemma}[active links]\label{lem:tw-active}
Let $c\in\R$, $t\in[0,1]$, and let $u:\R\to\R$ be bounded and $1$-periodic.
\begin{enumerate}[label=\textup{(\alph*)},leftmargin=*]
\item If, for given $y$, the point $x$ minimizes $x'\mapsto tu(x')+L_c(x',y)$, or if, for
given $x$, the point $y$ maximizes $y'\mapsto tu(y')-L_c(x,y')$, then
$|v(x,y)-v_c|\le R$, $|\partial_xL_c(x,y)|\le B$ and $|\partial_yL_c(x,y)|\le B$.
\item If $u$ is continuous, the minimum and the maximum in \textup{(a)} are attained.
\end{enumerate}
\end{lemma}

\begin{proof}
(a) Consider the first case. For $k\in\Z$ we have $tu(x+k)=tu(x)$, so
$L_c(x,y)\le L_c(x+k,y)$. Choose $k$ with $w=y-x-k-\Omega-dv_c\in[0,1)$; then
$v(x+k,y)-v_c=w/d\in[0,1/d)$. By \eqref{eq:tw-quad},
\[
 a_c-d\eta_{\mathsf r}+\tfrac12d\,\mathsf t_-(v-v_c)^2\le L_c(x,y)\le L_c(x+k,y)
 \le a_c+d\eta_{\mathsf r}+\frac{\mathsf t_+}{2d},
\]
so $(v-v_c)^2\le(\mathsf t_+/d^2+4\eta_{\mathsf r})/\mathsf t_-=R^2$. The second case is the
same, with $y+k$ in place of $x+k$. By \eqref{eq:tw-deriv}, $\partial_yL_c=\ell'(v)-c+
\mathsf r_v$ and $\partial_xL_c=-(\ell'(v)-c)-\mathsf r_v+d\,\mathsf r_x$, and
$|\ell'(v)-c|=|\ell'(v)-\ell'(v_c)|\le\mathsf t_+|v-v_c|\le\mathsf t_+R$; this gives the
bounds for the derivatives.

(b) By \eqref{eq:tw-quad} the function $x'\mapsto tu(x')+L_c(x',y)$ is continuous and tends to
$+\infty$ as $|x'|\to\infty$; similarly for the maximum.
\end{proof}

\begin{proposition}[calibrated solutions]\label{prop:tw-solutions}
For every $c\in\R$ there is exactly one number $\aM(c)$ with the following property: there is
$U\in\mathcal U_c$ such that
\begin{equation*}
 U(y)-U(x)\le L(x,y)+\aM(c)\qquad\text{for all }x,y\in\R \tag{K}\label{eq:tw-K}
\end{equation*}
and such that \textup{(K$^-$)} for every $y$ there is $x$ with equality in \eqref{eq:tw-K},
or \textup{(K$^+$)} for every $x$ there is $y$ with equality in \eqref{eq:tw-K}. Functions
$U\in\mathcal U_c$ with \eqref{eq:tw-K} and \textup{(K$^-$)} are called \emph{backward
solutions} of class $c$, those with \eqref{eq:tw-K} and \textup{(K$^+$)} \emph{forward
solutions}; both exist. Moreover:
\begin{enumerate}[label=\textup{(\alph*)},leftmargin=*]
\item if\/ $U\in\mathcal U_c$ satisfies \eqref{eq:tw-K} with some constant $\beta$ in place of
$\aM(c)$, then $\beta\ge\aM(c)$;
\item for every backward solution $U$ the function $U-cx$ is $B$-Lipschitz, and $U$ is
$K$-semiconcave: if $x$ realizes the equality in \textup{(K$^-$)} at $y$, then
$U(z)\le U(y)+L_y(x,y)(z-y)+K(z-y)^2/2$ for all $z$;
\item for every forward solution $U$ the function $U-cx$ is $B$-Lipschitz, and $U$ is
$K$-semiconvex: if $y$ realizes the equality in \textup{(K$^+$)} at $x$, then
$U(z)\ge U(x)-L_x(x,y)(z-x)-K(z-x)^2/2$ for all $z$.
\end{enumerate}
In particular all solutions of class $c$ are $(B+|c|)$-Lipschitz.
\end{proposition}

\begin{proof}
Let $C_{\rm per}$ be the Banach space of continuous $1$-periodic functions with the supremum
norm. For $0<t<1$ and $u\in C_{\rm per}$ put
\[
 T^-_tu(y)=\min_x\bigl[tu(x)+L_c(x,y)\bigr],\qquad
 T^+_tu(x)=\max_y\bigl[tu(y)-L_c(x,y)\bigr];
\]
the extrema exist by Lemma~\ref{lem:tw-active}\,(b).

\emph{Step 1: $T^-_t$ maps $C_{\rm per}$ into $C_{\rm per}$, its values are $B$-Lipschitz,
and it is a contraction with factor $t$.} Since $L_c(x+1,y+1)=L_c(x,y)$, replacing $x$ by
$x+1$ shows that $T^-_tu$ is $1$-periodic. Fix $y$ and a minimizing $x$. For every $z$,
\begin{multline*}
 T^-_tu(z)\le tu(x)+L_c(x,z)=T^-_tu(y)+L_c(x,z)-L_c(x,y)\\
 \le T^-_tu(y)+\partial_yL_c(x,y)(z-y)+\tfrac K2(z-y)^2,
\end{multline*}
since $\partial_y^2L_c=L_{yy}\le K$. By Lemma~\ref{lem:tw-active}\,(a), $|\partial_yL_c(x,y)|
\le B$, so Lemma~\ref{lem:tw-lip} shows that $T^-_tu$ is $B$-Lipschitz. Finally
$|T^-_tu(y)-T^-_tw(y)|\le t\|u-w\|$, since the two minimized functions differ by at most
$t\|u-w\|$.

\emph{Step 2: the discounted solutions.} Let $u_t\in C_{\rm per}$ be the fixed point of
$T^-_t$, $w_t=u_t-u_t(0)$ and $s_t=(1-t)u_t(0)$. Then
\begin{equation}\label{eq:tw-disc}
 w_t(y)+s_t=\min_x\bigl[tw_t(x)+L_c(x,y)\bigr]\qquad\text{for all }y.
\end{equation}
The function $w_t$ is $B$-Lipschitz, $1$-periodic and vanishes at $0$; every $y$ is congruent
to a point of $[-\frac12,\frac12]$, so $|w_t|\le B/2$. Taking $y=0$ in \eqref{eq:tw-disc} we
get $|s_t-\min_xL_c(x,0)|\le B/2$.

\emph{Step 3: the limit $t\uparrow1$.} By the Arzel\`a--Ascoli theorem there are $t_n\uparrow1$
such that $w_{t_n}\to w$ uniformly on $[0,1]$, hence on $\R$, and $s_{t_n}\to-\beta$ for some
$\beta\in\R$. Fix $y$ and let $J_y=\{x:|y-x-\Omega-dv_c|\le dR\}$. By
Lemma~\ref{lem:tw-active}\,(a), applied with $t=t_n$ and $u=w_{t_n}$ and with $t=1$ and $u=w$,
the minima in \eqref{eq:tw-disc} for $t=t_n$ and the minimum of $w(x)+L_c(x,y)$ are attained
in the compact set $J_y$. On $J_y$ the functions $t_nw_{t_n}+L_c(\cdot,y)$ converge
uniformly to $w+L_c(\cdot,y)$, so their minima converge, and
$w(y)-\beta=\min_x[w(x)+L_c(x,y)]$. For $U=w+cx\in\mathcal U_c$ this means that
\eqref{eq:tw-K} holds with $\beta$ in place of $\aM(c)$, together with \textup{(K$^-$)}.

\emph{Step 4: forward.} The same three steps for $T^+_t$ (with the lower support
$T^+_tu(z)\ge tu(y)-L_c(z,y)\ge T^+_tu(x)-\partial_xL_c(x,y)(z-x)-\frac K2(z-x)^2$ at a
maximizing $y$, and with $s_t=(1-t)u_t(0)$ satisfying $|s_t-\max_y(-L_c(0,y))|\le B/2$) give
$U'\in\mathcal U_c$ with \eqref{eq:tw-K} for a constant $\beta'$ and with \textup{(K$^+$)}.

\emph{Step 5: uniqueness of the constant, and \textup{(a)}.} Let $U_1\in\mathcal U_c$ satisfy
\eqref{eq:tw-K} with a constant $\beta_1$ together with \textup{(K$^-$)} or \textup{(K$^+$)},
and let $U_2\in\mathcal U_c$ satisfy \eqref{eq:tw-K} with a constant $\beta_2$. Choosing
successively points of equality we obtain, for every $N\ge1$, points $x_0,\dots,x_N$ with
$U_1(x_{i+1})-U_1(x_i)=L(x_i,x_{i+1})+\beta_1$ for $0\le i<N$ (going backward from $x_N$
under \textup{(K$^-$)}, forward from $x_0$ under \textup{(K$^+$)}). Summing these equalities
and the inequalities \eqref{eq:tw-K} for $U_2$ along the same links, we get
\[
 (U_2-U_1)(x_N)-(U_2-U_1)(x_0)\le N(\beta_2-\beta_1).
\]
The function $U_2-U_1$ is continuous and $1$-periodic, hence bounded; letting $N\to\infty$ we
obtain $\beta_2\ge\beta_1$. If both $U_1,U_2$ are of the kind of $U_1$, then also
$\beta_1\ge\beta_2$. This proves that the constant is the same for all functions as in the
statement, and it defines $\aM(c)$; it also proves (a), and Steps~3 and~4 show that both kinds
of solutions exist.

\emph{Step 6: \textup{(b)} and \textup{(c)}.} Let $U$ be a backward solution and $u=U-cx$.
Then $u(y)=\min_x[u(x)+L_c(x,y)]+\aM(c)$, and $x$ realizes the equality in \textup{(K$^-$)}
at $y$ if and only if it is a minimizer. The computation of Step~1 with $t=1$ shows that $u$
is $B$-Lipschitz and that $U(z)\le U(x)+L(x,z)+\aM(c)=U(y)+L(x,z)-L(x,y)\le U(y)
+L_y(x,y)(z-y)+K(z-y)^2/2$. The forward case is symmetric, with
$U(z)\ge U(y)-L(z,y)-\aM(c)=U(x)-(L(z,y)-L(x,y))$ and $L_{xx}\le K$.
\end{proof}

\begin{definition}\label{def:tw-calibrated}
Let $U\in\mathcal U_c$ satisfy \eqref{eq:tw-K}. A sequence $(x_i)_{i\in I}$, where $I$ is an
interval of\/ $\Z$, is \emph{calibrated by $U$} if
$U(x_{i+1})-U(x_i)=L(x_i,x_{i+1})+\aM(c)$ whenever $i,i+1\in I$. The pairs
$(x_i,x_{i+1})$ are its \emph{links}.
\end{definition}

Calibration is preserved by integer translations, $(x_i)\mapsto(x_i+k)$, and by shifts of the
index. If $(x_i,x_{i+1})$ is a link of a sequence calibrated by $U$, then $x_i$ minimizes
$x\mapsto u(x)+L_c(x,x_{i+1})$ and $x_{i+1}$ maximizes $y\mapsto u(y)-L_c(x_i,y)$, where
$u=U-cx$. By Lemma~\ref{lem:tw-active},
\begin{equation}\label{eq:tw-linkbound}
 |v_i-v_c|\le R,\qquad |{-L_x(x_i,x_{i+1})}-c|\le B,\qquad |L_y(x_i,x_{i+1})-c|\le B
\end{equation}
for every link of every sequence calibrated by a function with \eqref{eq:tw-K}.

\begin{lemma}[calibrated sequences]\label{lem:tw-calibrated}
Let $U\in\mathcal U_c$ satisfy \eqref{eq:tw-K}.
\begin{enumerate}[label=\textup{(\alph*)},leftmargin=*]
\item If the triple $(x_{i-1},x_i,x_{i+1})$ is calibrated by $U$, then $U$ is
differentiable at $x_i$ and $U'(x_i)=L_y(x_{i-1},x_i)=-L_x(x_i,x_{i+1})$. Moreover
$|U(z)-U(x_i)-U'(x_i)(z-x_i)|\le K(z-x_i)^2/2$ for all $z$. Consequently, with
$p_i=U'(x_i)$, the points $(x_i,p_i)$, $i$ interior in $I$, of a calibrated sequence
$(x_i)_{i\in I}$ satisfy $F(x_i,p_i)=(x_{i+1},p_{i+1})$ whenever $i,i+1$ are interior.
\item A calibrated finite sequence $(x_0,\dots,x_n)$ minimizes $\sum_{i<n}L(y_i,y_{i+1})$
among all sequences $(y_0,\dots,y_n)$ with $y_0=x_0$, $y_n=x_n$.
\item Let $U$ be a backward solution. For every $y$ there is a sequence $(x_i)_{i\le0}$
calibrated by $U$ with $x_0=y$. With $p_i=U'(x_i)$ for $i<0$ and the \emph{end momentum}
$p_0=L_y(x_{-1},x_0)$, the sequence $(x_i,p_i)_{i\le0}$ is a backward orbit of $F$:
$F(x_i,p_i)=(x_{i+1},p_{i+1})$ for $i<0$; and $U(z)\le U(y)+p_0(z-y)+K(z-y)^2/2$ for all
$z$. Symmetrically, if $U$ is a forward solution, for every $y$ there is a sequence
$(x_i)_{i\ge0}$ calibrated by $U$ with $x_0=y$; with $p_i=U'(x_i)$ for $i>0$ and the end
momentum $p_0=-L_x(x_0,x_1)$ it is a forward orbit of $F$, and
$U(z)\ge U(y)+p_0(z-y)-K(z-y)^2/2$ for all $z$.
\end{enumerate}
The sequences of\/ \textup{(c)} with their momenta are called \emph{calibrated half-orbits}
\textup{(}backward, respectively forward\textup{)}. For every $i$ of a calibrated half-orbit,
including the end, $p_i=L_y(x_{i-1},x_i)$ in the backward case and $p_i=-L_x(x_i,x_{i+1})$
in the forward case.
\end{lemma}

\begin{proof}
(a) By \eqref{eq:tw-K}, for all $z$,
\[
 \phi_-(z):=U(x_{i+1})-L(z,x_{i+1})-\aM(c)\;\le\;U(z)\;\le\;
 \phi_+(z):=U(x_{i-1})+L(x_{i-1},z)+\aM(c),
\]
and by calibration both inequalities are equalities at $z=x_i$. The $C^2$ function
$\phi_+-\phi_-$ is nonnegative and vanishes at $x_i$, so its derivative vanishes there:
$L_y(x_{i-1},x_i)=-L_x(x_i,x_{i+1})=:p_i$. Since $|\phi_\pm''|\le K$, we get
$\phi_\pm(z)=U(x_i)+p_i(z-x_i)+e_\pm(z)$ with $|e_\pm(z)|\le K(z-x_i)^2/2$, which gives the
quadratic estimate and the differentiability. If $i$ and $i+1$ are interior, then
$p_i=-L_x(x_i,x_{i+1})$ and $p_{i+1}=L_y(x_i,x_{i+1})$, which is the definition of
$F(x_i,p_i)=(x_{i+1},p_{i+1})$.

(b) By \eqref{eq:tw-K}, $\sum_{i<n}L(y_i,y_{i+1})\ge U(x_n)-U(x_0)-n\aM(c)=
\sum_{i<n}L(x_i,x_{i+1})$.

(c) Using \textup{(K$^-$)} choose $x_{-1}$ realizing the equality at $x_0=y$, then $x_{-2}$
realizing it at $x_{-1}$, and so on. By (a), for $i\le-1$ we have
$p_i=U'(x_i)=-L_x(x_i,x_{i+1})$ and $p_i=L_y(x_{i-1},x_i)$, and $p_0=L_y(x_{-1},x_0)$ by
definition; hence $F(x_i,p_i)=(x_{i+1},L_y(x_i,x_{i+1}))=(x_{i+1},p_{i+1})$ for $i<0$. The
supergradient inequality is Proposition~\ref{prop:tw-solutions}\,(b) at $y$ with the point
$x_{-1}$. The forward case is symmetric.
\end{proof}

\subsection{A priori estimates and localization}\label{ss:tw-apriori}

\begin{proposition}[a priori estimates]\label{prop:tw-apriori}
Let $c\in\R$.
\begin{enumerate}[label=\textup{(\alph*)},leftmargin=*]
\item $|\aM(c)+C_L-c\Omega+d(\ell(v_c)-cv_c)|\le d\,\eta_{\mathsf r}$, that is,
$|\aM(c)+a_c|\le d\eta_{\mathsf r}$.
\item Let $U\in\mathcal U_c$ satisfy \eqref{eq:tw-K} and $u=U-cx$. For every finite sequence
$(x_0,\dots,x_N)$ calibrated by $U$,
\begin{equation}\label{eq:tw-window}
 \sum_{i=0}^{N-1}(v_i-v_c)^2\le\frac{2\operatorname{osc}u}{d\,\mathsf t_-}
 +\frac{4N\eta_{\mathsf r}}{\mathsf t_-},
\end{equation}
where $\operatorname{osc}u=\max u-\min u$; for a solution $\operatorname{osc}u\le B/2$.
Consequently, for every sequence calibrated by a solution of class $c$ and indexed by
$i\ge0$ or by $i\le0$,
\[
 \limsup_{N\to\infty}N^{-1}\textstyle\sum(v_i-v_c)^2\le4\eta_{\mathsf r}/\mathsf t_-,
\]
the sum being over $N$ consecutive links starting at the finite end.
\end{enumerate}
\end{proposition}

\begin{proof}
(a) Let $U$ be a solution of class $c$ and $u=U-cx$. Put $\Theta=\Omega+dv_c$ and
$x_i=i\Theta$; then $v(x_i,x_{i+1})=v_c$ and $L(x_i,x_{i+1})\le C_L+d\ell(v_c)+d\eta_{\mathsf
r}$. Summing \eqref{eq:tw-K} over $0\le i<N$,
\[
 cN\Theta-\operatorname{osc}u\le U(N\Theta)-U(0)\le N\bigl(C_L+d\ell(v_c)+d\eta_{\mathsf r}
 +\aM(c)\bigr).
\]
Dividing by $N$ and letting $N\to\infty$ we get $\aM(c)\ge-a_c-d\eta_{\mathsf r}$. Next, by
Proposition~\ref{prop:tw-solutions} we may take $U$ backward, and choose points
$x_0,\dots,x_N$ calibrated by $U$ (backward from $x_N$). Then
\begin{equation}\label{eq:tw-sumcal}
 \sum_{i=0}^{N-1}\bigl[L_c(x_i,x_{i+1})+\aM(c)\bigr]=u(x_N)-u(x_0)\le\operatorname{osc}u .
\end{equation}
By \eqref{eq:tw-quad} each term is at least $a_c+\aM(c)-d\eta_{\mathsf r}$, so
$\aM(c)\le-a_c+d\eta_{\mathsf r}+N^{-1}\operatorname{osc}u$ for all $N$.

(b) Identity \eqref{eq:tw-sumcal} holds for every calibrated finite sequence. By
\eqref{eq:tw-quad} and (a), $L_c(x_i,x_{i+1})+\aM(c)\ge-2d\eta_{\mathsf r}+\frac12d\,
\mathsf t_-(v_i-v_c)^2$, and \eqref{eq:tw-window} follows. For a solution $u$ is $B$-Lipschitz
and $1$-periodic (Proposition~\ref{prop:tw-solutions}), so $\operatorname{osc}u\le B/2$.
Dividing \eqref{eq:tw-window} by $N$ gives the last statement.
\end{proof}

\begin{proposition}[localization]\label{prop:tw-local}
Let $h_-$, $h_+$ be continuous $1$-periodic functions with invariant graphs, and let $c\in\R$
and $\delta_g>0$ satisfy
\begin{equation}\label{eq:tw-gap}
 \max h_-+\delta_g\le c\le\min h_+-\delta_g,\qquad \delta_g>2\eta'_{\mathsf r},\qquad
 \delta_g>4\,\mathsf t_+\sqrt{\eta_{\mathsf r}/\mathsf t_-} .
\end{equation}
Then every calibrated half-orbit $(x_i,p_i)$ of a backward or forward solution of class $c$,
including its end momentum, satisfies $h_-(x_i)<p_i<h_+(x_i)$ for all $i$.
\end{proposition}

\begin{proof}
Let $(x_i,p_i)_{i\le0}$ be a backward calibrated half-orbit, and suppose that
$p_j\ge h_+(x_j)$ for some $j\le0$. By Lemma~\ref{lem:tw-calibrated}\,(c) it is a piece of an
orbit of $F$, and by Lemma~\ref{lem:tw-regions}\,(a) the set $\{p\ge h_+(x)\}$ is invariant
under $F$ and $F^{-1}$; so $p_i\ge h_+(x_i)\ge c+\delta_g$ for all $i\le0$. For a link
$(x_i,x_{i+1})$, $i\le-1$, we have $p_{i+1}=L_y(x_i,x_{i+1})=\ell'(v_i)+\mathsf r_v$, hence
$\ell'(v_i)-c\ge\delta_g-\sup|\mathsf r_v|>\delta_g/2$, because
$\sup|\mathsf r_v|\le\eta'_{\mathsf r}<\delta_g/2$. Since $\ell'(v_i)-\ell'(v_c)\le\mathsf t_+
(v_i-v_c)$ when $v_i\ge v_c$, and $\ell'(v_i)-c\le0$ when $v_i<v_c$, we get
$v_i-v_c>\delta_g/(2\mathsf t_+)$, and so $(v_i-v_c)^2>s:=\delta_g^2/(4\mathsf t_+^2)$ for all
$i\le-1$. By \eqref{eq:tw-gap}, $s>4\eta_{\mathsf r}/\mathsf t_-$, which contradicts
Proposition~\ref{prop:tw-apriori}\,(b). If $p_j\le h_-(x_j)$ for some $j$, the same argument
gives $\ell'(v_i)-c<-\delta_g/2$ and $v_i-v_c<-\delta_g/(2\mathsf t_+)$ for all $i\le-1$, with
the same contradiction.

For a forward calibrated half-orbit $(x_i,p_i)_{i\ge0}$ we use
$p_i=-L_x(x_i,x_{i+1})=\ell'(v_i)+\mathsf r_v-d\,\mathsf r_x$ for $i\ge0$ and
$|\mathsf r_v-d\,\mathsf r_x|\le\eta'_{\mathsf r}<\delta_g/2$; the rest is the same.
\end{proof}

\subsection{Order, rotation number, the function \texorpdfstring{$\aM$}{alpha}}
\label{ss:tw-order}

For a solution $U$ of class $c$ (backward or forward) let $P_U\subset\R$ be the set of the
points $x_0$ of all bi-infinite sequences $(x_i)_{i\in\Z}$ calibrated by $U$, and let
$\mathcal N(U)\subset\T\times\R$ be the set of the points $(x_0\bmod1,U'(x_0))$, $x_0\in P_U$
\textup{(}$U'(x_0)$ exists by Lemma~\ref{lem:tw-calibrated}\,(a)\textup{)}.

\begin{proposition}[order and rotation number]\label{prop:tw-order}
Let $U$ be a solution of class $c$.
\begin{enumerate}[label=\textup{(\alph*)},leftmargin=*]
\item $\mathcal N(U)$ is nonempty, compact and invariant under $f$, and it is the graph of a
$K$-Lipschitz function over its projection to $\T$. For every point $x_0\in P_U$ there is
exactly one bi-infinite sequence calibrated by $U$ through $x_0$, namely the projection of
the $F$-orbit of $(x_0,U'(x_0))$.
\item If $(x_i)$, $(y_i)$ are bi-infinite sequences calibrated by $U$ and $x_0<y_0$, then
$x_i<y_i$ for all $i$. The map $x_0\mapsto x_1$ of\/ $P_U$ onto itself extends to an
increasing homeomorphism $g=g_U$ of\/ $\R$ with $g(x+1)=g(x)+1$.
\item The rotation number $\rot(c)$ of $g_U$ \textup{(}Lemma~\ref{lem:tw-rotnum}\textup{)} is
the same for all solutions of class $c$, backward and forward, and
$|x_i-x_0-i\rot(c)|\le1$ for every bi-infinite calibrated sequence and every $i\in\Z$.
\item $|\rot(c)-\Omega-d\,v_c|\le2d\sqrt{\eta_{\mathsf r}/\mathsf t_-}$.
\end{enumerate}
\end{proposition}

\begin{proof}[Proof of \textup{(a)} and \textup{(b)}]
\emph{Uniqueness through a point.} If two bi-infinite sequences $(x_i)$, $(y_i)$ calibrated
by $U$ have $x_j=y_j$ for some $j$, then by Lemma~\ref{lem:tw-calibrated}\,(a) the points
$(x_i,U'(x_i))$ and $(y_i,U'(y_i))$ are the $F$-orbits of the same point $(x_j,U'(x_j))$, so
$x_i=y_i$ for all $i$.

\emph{Order.} For $a<a'$ and $b<b'$ we have
\[
 L(a,b)+L(a',b')-L(a,b')-L(a',b)=\int_a^{a'}\!\!\int_b^{b'}L_{xy}\,dy\,dx<0,
\]
that is,
\begin{equation}\label{eq:tw-monge}
 L(a,b)+L(a',b')<L(a,b')+L(a',b)\qquad(a<a',\ b<b').
\end{equation}
Let $x_0<y_0$ and suppose that $y_1<x_1$. By calibration and \eqref{eq:tw-K},
\[
 L(x_0,x_1)+L(y_0,y_1)+2\aM(c)=\bigl(U(y_1)-U(x_0)\bigr)+\bigl(U(x_1)-U(y_0)\bigr)
 \le L(x_0,y_1)+L(y_0,x_1)+2\aM(c),
\]
which contradicts \eqref{eq:tw-monge} with $a=x_0$, $a'=y_0$, $b=y_1$, $b'=x_1$. The case
$y_1=x_1$ is excluded by the uniqueness through a point. So $x_1<y_1$, and by induction
$x_i<y_i$ for $i\ge0$. If $y_{-1}\le x_{-1}$ for some sequences with $x_0<y_0$, equality is
excluded as before, and $y_{-1}<x_{-1}$ gives $y_0<x_0$ by what was just proved. Induction
gives $x_i<y_i$ for all $i$.

\emph{Compactness.} By \eqref{eq:tw-linkbound}, $|x_{i+1}-x_i-\Omega-dv_c|\le dR$ for every
link. Let $(x^n_i)$ be bi-infinite sequences calibrated by $U$ with $x^n_0\to x$. Then for
each $i$ the sequence $(x^n_i)_n$ is bounded, and a diagonal subsequence converges for all
$i$; since $U$ and $L$ are continuous, the limit is a bi-infinite sequence calibrated by $U$
through $x$. By the uniqueness through a point the whole sequence $(x^n_i)_n$ converges to it
for every $i$. In particular $P_U$ is closed, and $P_U+1=P_U$.

\emph{Existence.} Let $U$ be a backward solution and $(x_i)_{i\le0}$ a backward calibrated
sequence (Lemma~\ref{lem:tw-calibrated}\,(c)). Let $k_n\in\Z$ with $x_{-n}-k_n\in[0,1)$ and
put $z^n_i=x_{i-n}-k_n$ for $i\le n$. These sequences are calibrated, $z^n_0\in[0,1)$, and by
the link bound $(z^n_i)_n$ is bounded for each $i$. A diagonal subsequence converges for all
$i\in\Z$, and the limit is a bi-infinite calibrated sequence. For a forward solution we use
$z^n_i=x_{i+n}-k_n$, $i\ge-n$. So $P_U\ne\emptyset$.

\emph{Proof of \textup{(a)}.} For $x_0\in P_U$ with sequence $(x_i)$ we have
$U'(x_0)=-L_x(x_0,x_1)$, and $|U'(x_0)-c|\le B$ by \eqref{eq:tw-linkbound}. If
$x^n_0\in P_U$, $x^n_0\to x$, then $x\in P_U$ and $x^n_1\to x_1$ by the compactness step, so
$U'(x^n_0)=-L_x(x^n_0,x^n_1)\to U'(x)$. Hence $\mathcal N(U)$ is closed and bounded, i.e.\
compact. If $(x_i)$ is calibrated, so is $(x_{i+1})$, and
$f(x_0\bmod1,U'(x_0))=(x_1\bmod1,U'(x_1))$; with the inverse shift this gives
$f(\mathcal N(U))=\mathcal N(U)$. The momentum $U'(x_0)$ depends only on $x_0$, so
$\mathcal N(U)$ is a graph over its projection. If $x,y\in P_U$, then by
Lemma~\ref{lem:tw-calibrated}\,(a) with $a=U'(x)$, $b=U'(y)$, $h=y-x$,
\[
 \bigl|U(y)-U(x)-ah\bigr|\le\tfrac K2h^2,\qquad \bigl|U(x)-U(y)+bh\bigr|\le\tfrac K2h^2 .
\]
Adding the two quantities inside the absolute values we get $|(b-a)h|\le Kh^2$, i.e.\
$|U'(y)-U'(x)|\le K|y-x|$. This proves (a).

\emph{Proof of \textup{(b)}.} The order statement was proved above. Let $g_0:P_U\to P_U$ be
the map $x_0\mapsto x_1$; it is well defined by the uniqueness through a point, strictly
increasing by the order, bijective (its inverse is $x_0\mapsto x_{-1}$), continuous by the
compactness step, and $g_0(x+1)=g_0(x)+1$. The complement of $P_U$ is a union of disjoint
bounded open intervals, the \emph{gaps} (bounded since $P_U\neq\emptyset$ and $P_U+1=P_U$).
If $(a,b)$ is a gap, then $(g_0(a),g_0(b))$ is a gap: a point of $P_U$ in it would have its
preimage under $g_0$ in $(a,b)$. Define $g=g_0$ on $P_U$ and
$g(a+s(b-a))=g_0(a)+s(g_0(b)-g_0(a))$, $0<s<1$, on each gap $(a,b)$. Then $g$ is strictly
increasing, $g(x+1)=g(x)+1$, and $g$ maps $\R$ onto $\R$ ($P_U$ onto $P_U$, each gap onto a
gap, and the inverse map of gaps is also onto). An increasing bijection of $\R$ is a
homeomorphism.
\end{proof}

\begin{lemma}[rotation numbers]\label{lem:tw-rotnum}
Let $g$ be an increasing homeomorphism of\/ $\R$ with $g(x+1)=g(x)+1$.
\begin{enumerate}[label=\textup{(\alph*)},leftmargin=*]
\item The limit $\rot(g)=\lim_{j\to\infty}(g^j(x)-x)/j$ exists and does not depend on $x$, and
$|g^j(x)-x-j\rot(g)|\le1$ for all $x\in\R$ and $j\in\Z$.
\item If\/ $g^q(x)=x+m$ for some $x$, $m\in\Z$ and $q\ge1$, then $\rot(g)=m/q$.
\item If\/ $\rot(g)=m/q$ with $m\in\Z$, $q\ge1$, put $G=g^q-m$. For every $x$ the sequence
$(G^k(x))_{k\in\Z}$ is monotone, $|G^k(x)-x|\le1$, and its limits as $k\to\pm\infty$ are fixed
points of $G$. In particular $G$ has fixed points.
\end{enumerate}
\end{lemma}

\begin{proof}
(a) Put $\phi_j(x)=g^j(x)-x$; it is continuous and $1$-periodic. If $x\le y<x+1$, then
$g^j(x)\le g^j(y)<g^j(x)+1$, hence $\phi_j(y)-\phi_j(x)\in(-1,1)$; so
$M_j=\max\phi_j$ and $m_j=\min\phi_j$ satisfy $M_j-m_j\le1$. From
$\phi_{j+k}(x)=\phi_j(g^k(x))+\phi_k(x)$ we get $M_{j+k}\le M_j+M_k$ and
$m_{j+k}\ge m_j+m_k$. For fixed $k\ge1$ write $j=nk+s$ with $0\le s<k$; then
$M_j\le nM_k+M_s$, so $\limsup_jM_j/j\le M_k/k$ for every $k$, and $\lim M_j/j=\inf_kM_k/k$.
Similarly $\lim m_j/j=\sup_km_k/k$. Since $M_j-m_j\le1$ the two limits coincide; call them
$\rot(g)$. Then $m_j\le j\rot(g)\le M_j$, and $\phi_j(x)\in[m_j,M_j]$ gives
$|\phi_j(x)-j\rot(g)|\le1$ for $j\ge1$. For $j=-k<0$ we have
$\phi_{-k}(x)=-\phi_k(g^{-k}(x))$, and the estimate follows.

(b) $g^{kq}(x)=x+km$ for all $k\ge1$, so $|km-kq\rot(g)|\le1$ for all $k$.

(c) $G$ is an increasing homeomorphism, and $G^k(x)=g^{kq}(x)-km$; by (a),
$|G^k(x)-x|=|g^{kq}(x)-x-kq\rot(g)|\le1$. If $G(x)\ge x$, applying the increasing maps
$G^k$ gives $G^{k+1}(x)\ge G^k(x)$ for all $k\in\Z$; if $G(x)\le x$ the sequence is
nonincreasing. A bounded monotone sequence converges, and by continuity the limits
$z_\pm=\lim_{k\to\pm\infty}G^k(x)$ satisfy $G(z_\pm)=z_\pm$.
\end{proof}

We write $\bar g$ for the homeomorphism of $\T$ induced by such a $g$.

To prove Proposition~\ref{prop:tw-order}\,(c) we use invariant measures. Let $\mathcal P$ be
the set of $f$-invariant Borel probability measures on $\T\times\R$ with compact support.
For $(x,p)\in\T\times\R$ with a lift $\tilde x$ put
$\theta(x,p)=y(\tilde x,p)-\tilde x$ and $\lambda(x,p)=L(\tilde x,y(\tilde x,p))$; these are
continuous functions on $\T\times\R$ by Lemma~\ref{lem:tw-step}. For $\mu\in\mathcal P$ put
$\rot(\mu)=\int\theta\,d\mu$ and $A(\mu)=\int\lambda\,d\mu$. Weak$^*$ convergence of measures
supported in a fixed compact set $X\subset\T\times\R$ is convergence of the integrals of all
continuous functions on $X$; the set of Borel probability measures on $X$ is weak$^*$
sequentially compact \cite[\S6.1]{Walters82}. If $\mu\in\mathcal P$, then
$\operatorname{supp}\mu$ is
compact and $f(\operatorname{supp}\mu)=\operatorname{supp}\mu$, since $f_*\mu=\mu$ and $f$
is a homeomorphism.

\begin{lemma}[minimizing measures]\label{lem:tw-measures}
Let $c\in\R$.
\begin{enumerate}[label=\textup{(\alph*)},leftmargin=*]
\item For every $\mu\in\mathcal P$, $c\rot(\mu)-A(\mu)\le\aM(c)$. Equality holds if and only
if $\operatorname{supp}\mu\subset\mathcal N(U)$ for one solution $U$ of class $c$, and then
$\operatorname{supp}\mu\subset\mathcal N(U)$ for every solution $U$ of class $c$, backward
and forward.
\item For every solution $U$ of class $c$ there is $\mu\in\mathcal P$ with
$\operatorname{supp}\mu\subset\mathcal N(U)$.
\item If\/ $\mu\in\mathcal P$ and $\operatorname{supp}\mu\subset\mathcal N(U)$, then
$\rot(\mu)=\rot(g_U)$.
\end{enumerate}
A measure with equality in \textup{(a)} is called \emph{minimizing} for $c$.
\end{lemma}

\begin{proof}
(a) Let $U\in\mathcal U_c$ satisfy \eqref{eq:tw-K}, $u=U-cx$, and define on $\T\times\R$ the
continuous function
\[
 \delta_U(x,p)=L_c(\tilde x,y)+\aM(c)-u(y)+u(\tilde x)\ge0,\qquad y=y(\tilde x,p).
\]
Since $u$ is $1$-periodic, $u(y)=(u\circ\pi)(f(x,p))$, where $\pi(x,p)=x$, and
$\int u\circ\pi\circ f\,d\mu=\int u\circ\pi\,d\mu$ by invariance. Hence
$0\le\int\delta_U\,d\mu=A(\mu)-c\rot(\mu)+\aM(c)$. Equality holds if and only if
$\delta_U=0$ on $\operatorname{supp}\mu$. If $\delta_U=0$ on $\operatorname{supp}\mu$ and
$(x,p)\in\operatorname{supp}\mu$, let
$(x_i,p_i)=F^i(\tilde x,p)$; all these points project into $\operatorname{supp}\mu$, so
every link
$(x_i,x_{i+1})$ is calibrated by $U$, $(x_i)$ is a bi-infinite calibrated sequence, and
$p=-L_x(x_0,x_1)=U'(x_0)$; thus $(x,p)\in\mathcal N(U)$. Conversely, if
$\operatorname{supp}\mu\subset\mathcal N(U)$ for a solution $U$, then $\delta_U=0$ on
$\operatorname{supp}\mu$. Since
the equality does not depend on $U$, the last assertion follows.

(b) Let $z\in\mathcal N(U)$ and $\mu_n=n^{-1}\sum_{j<n}\delta_{f^j(z)}$, measures on the
compact invariant set $\mathcal N(U)$. A subsequence converges weak$^*$ to a probability
measure $\mu$ on $\mathcal N(U)$, and for continuous $\phi$,
$|\int\phi\circ f\,d\mu_n-\int\phi\,d\mu_n|\le2\max|\phi|/n$; hence $\mu$ is invariant.

(c) On $\mathcal N(U)$ we have $\theta(x,p)=g_U(\tilde x)-\tilde x$. By invariance,
$\int(g_U^n(\tilde x)-\tilde x)\,d\mu=\sum_{j<n}\int\theta\circ f^j\,d\mu=n\rot(\mu)$, and
by Lemma~\ref{lem:tw-rotnum}\,(a) the integrand differs from $n\rot(g_U)$ by at most $1$.
Divide by $n$ and let $n\to\infty$.
\end{proof}

\begin{proof}[Proof of Proposition~\ref{prop:tw-order}, \textup{(c)} and \textup{(d)}]
(c) Let $U_1$ and $U_2$ be any two solutions of class $c$. There is a measure
$\mu\in\mathcal P$ supported in $\mathcal N(U_1)$ by Lemma~\ref{lem:tw-measures}\,(b); by
part (a) of that lemma it is minimizing and
supported in $\mathcal N(U_2)$; by (c), $\rot(g_{U_1})=\rot(\mu)=\rot(g_{U_2})$. For a
bi-infinite calibrated sequence, $x_i=g_U^i(x_0)$, and Lemma~\ref{lem:tw-rotnum}\,(a) gives
the estimate.

(d) Let $(x_i)$ be a bi-infinite calibrated sequence. Then $x_N-x_0=N\Omega+d\sum_{i<N}v_i$,
and by (c) $(x_N-x_0)/N\to\rot(c)$. By the Cauchy--Schwarz inequality and
Proposition~\ref{prop:tw-apriori}\,(b),
$\limsup_N|N^{-1}\sum_{i<N}(v_i-v_c)|\le2\sqrt{\eta_{\mathsf r}/\mathsf t_-}$.
\end{proof}

\begin{proposition}[the function $\aM$]\label{prop:tw-alpha}
For every $c$, $\aM(c)=\max_{\mu\in\mathcal P}[c\rot(\mu)-A(\mu)]$, the maximum being attained
exactly at the minimizing measures. The function $\aM$ is convex and continuously
differentiable, and $\aM'=\rot$; in particular $\rot$ is continuous and nondecreasing.
\end{proposition}

\begin{proof}
The formula follows from Lemma~\ref{lem:tw-measures}\,(a),(b). For each $c$ choose a
minimizing measure $\mu_c$; then $\rot(\mu_c)=\rot(c)$ by
Lemma~\ref{lem:tw-measures}\,(c) and Proposition~\ref{prop:tw-order}\,(c). For all $c,c'$,
\[
 \aM(c')\ge c'\rot(\mu_c)-A(\mu_c)=\aM(c)+(c'-c)\rot(c).
\]
Hence $\aM$ is convex (a supremum of affine functions), and for $c<c'$
\begin{equation}\label{eq:tw-subgrad}
 \rot(c)\le\frac{\aM(c')-\aM(c)}{c'-c}\le\rot(c').
\end{equation}
So $\rot$ is nondecreasing. By Proposition~\ref{prop:tw-order}\,(d), $\rot$ is bounded on
bounded sets ($v_c$ depends continuously on $c$), and by \eqref{eq:tw-subgrad} $\aM$ is
locally Lipschitz.

\emph{Continuity of $\rot$.} Let $c_n\to c$, and let $\mu_n$ be minimizing for $c_n$ with
$\operatorname{supp}\mu_n\subset\mathcal N(U_n)$ for solutions $U_n$ of class $c_n$. By
Proposition~\ref{prop:tw-order}\,(a) and \eqref{eq:tw-linkbound}, all these supports lie in
the compact set $X=\T\times[-M,M]$, $M=\sup_n|c_n|+B$. Every subsequence has a further
subsequence along which $\mu_n\to\mu$ weak$^*$; $\mu$ is a probability measure on $X$,
invariant (test with $\phi\circ f$, where $\phi$ is continuous on $\T\times\R$), and
$\rot(\mu_n)\to\rot(\mu)$, $A(\mu_n)\to A(\mu)$ since $\theta,\lambda$ are continuous on
$X$. By the continuity of $\aM$,
$c\rot(\mu)-A(\mu)=\lim(c_n\rot(\mu_n)-A(\mu_n))=\lim\aM(c_n)=\aM(c)$, so $\mu$ is minimizing
for $c$ and $\rot(\mu)=\rot(c)$. Thus $\rot(c_n)=\rot(\mu_n)\to\rot(c)$ along the
subsequence, hence along the whole sequence.

Letting $c'\to c$ in \eqref{eq:tw-subgrad} from either side and using the continuity of $\rot$
we get $\aM'(c)=\rot(c)$.
\end{proof}

\begin{lemma}[limits of solutions]\label{lem:tw-limit}
Let $c_n\to c$ and let $U_n$ be backward solutions of class $c_n$ with $U_n(0)=0$. Then a
subsequence converges uniformly on compact sets to a backward solution $V$ of class $c$.
If, along this subsequence, sequences $(x^n_i)_{i\in I}$ calibrated by $U_n$ converge to
$(x_i)_{i\in I}$ for every $i$, then $(x_i)_{i\in I}$ is calibrated by $V$. The same holds for
forward solutions.
\end{lemma}

\begin{proof}
By Proposition~\ref{prop:tw-solutions} the $U_n$ are $(B+\sup|c_n|)$-Lipschitz and vanish at
$0$. By the Arzel\`a--Ascoli theorem and a diagonal argument a subsequence converges
uniformly on compact sets to a continuous $V$, and $V(x+1)-V(x)=\lim c_n=c$. Since $\aM$ is
continuous, \eqref{eq:tw-K} passes to the limit. For given $y$ let $x_n$ realize
\textup{(K$^-$)} for $U_n$ at $y$; by \eqref{eq:tw-linkbound},
$|y-x_n-\Omega-dv_{c_n}|\le dR$, so $(x_n)$ is bounded, and at a limit point $x$ the equality
$V(y)-V(x)=L(x,y)+\aM(c)$ holds. Calibration passes to the limit in the same way. The
forward case is identical.
\end{proof}

\subsection{Minimal sets and uniqueness of solutions}\label{ss:tw-unique}

A \emph{minimal set} of a homeomorphism $\phi$ of a metric space is a nonempty compact set
$M$ with $\phi(M)=M$ which contains no smaller nonempty compact set with this property.

\begin{lemma}[minimal sets]\label{lem:tw-minimal}
\begin{enumerate}[label=\textup{(\alph*)},leftmargin=*]
\item Every nonempty compact set $Y$ with $\phi(Y)=Y$ contains a minimal set of $\phi$.
\item Let $g$ be as in Lemma~\ref{lem:tw-rotnum} with $\rot(g)\notin\Q$. Then $\bar g$ has no
periodic points and at most one minimal set. If\/ $M\ne\T$ is a minimal set of\/ $\bar g$ and
$I$ is a component of\/ $\T\setminus M$, the arcs $\bar g^j(I)$, $j\in\Z$, are pairwise
disjoint, and their lengths tend to $0$ as $|j|\to\infty$.
\end{enumerate}
\end{lemma}

\begin{proof}
(a) Order the nonempty compact subsets $Y'\subset Y$ with $\phi(Y')=Y'$ by inclusion. The
intersection of a chain is nonempty (finite intersection property), compact and invariant;
by Zorn's lemma there is a minimal element.

(b) A periodic point of $\bar g$ lifts to a point with $g^q(x)=x+m$, and
Lemma~\ref{lem:tw-rotnum}\,(b) would give $\rot(g)\in\Q$. Let $M\ne\T$ be minimal; then
$M\ne\emptyset$, and the components of $\T\setminus M$ are open arcs with end points in $M$;
$\bar g$ permutes them. If $\bar g^j(I)\cap I\ne\emptyset$ for some $j\ne0$, then
$\bar g^j(I)=I$; lifting $I$ to $(a,b)$ we get $g^j((a,b))=(a+k,b+k)$ for some $k\in\Z$,
hence $g^j(a)=a+k$ (for $j<0$ apply the same to $g^{-j}$), and $\bar g$ would have a periodic
point. So the arcs $\bar g^j(I)$ are pairwise disjoint, their total length is at most $1$,
and their lengths tend to $0$. Let $M'$ be another minimal set. Then $M\cap M'$ is compact and
invariant, so it is empty or equal to both; let it be empty. If $M=\T$, then $M'\subset M$
gives $M'=M$; otherwise $M'$ has positive distance $\eps$ from $M$. Take $z\in M'$; it lies in
a component $I$ of $\T\setminus M$, and $\bar g^j(z)\in\bar g^j(I)$, an arc with end points in
$M$, whose length tends to $0$. So $\dist(\bar g^j(z),M)\to0$, a contradiction.
\end{proof}

\begin{lemma}[uniqueness criterion]\label{lem:tw-core}
Let $U_1,U_2$ be two backward solutions of class $c$, or two forward solutions, and let
$Z\subset\T\times\R$ be a nonempty set such that
\begin{enumerate}[label=\textup{(\roman*)},leftmargin=*]
\item $Z\subset\mathcal N(U_1)\cap\mathcal N(U_2)$, and $U_1-U_2$ is constant on the set of
the lifts of the first coordinates of the points of $Z$;
\item every nonempty compact $f$-invariant subset of\/ $\mathcal N(U_1)$ or of\/
$\mathcal N(U_2)$ meets $Z$.
\end{enumerate}
Then $U_1-U_2$ is constant.
\end{lemma}

\begin{proof}
The function $\Delta=U_1-U_2$ is continuous and $1$-periodic; let $\kappa$ be its value on
the first coordinates of $Z$. Consider backward solutions. Let $\Delta(y)=\min\Delta$ and let
$(x_i)_{i\le0}$ be calibrated by $U_1$, $x_0=y$. By calibration for $U_1$ and \eqref{eq:tw-K}
for $U_2$, $\Delta(x_{i+1})-\Delta(x_i)\ge0$, so $\Delta(x_i)\le\Delta(y)$ and hence
$\Delta(x_i)=\min\Delta$ for all $i\le0$. As in the existence step of the proof of
Proposition~\ref{prop:tw-order}, a subsequence of the translated shifted sequences converges
to a bi-infinite sequence $(z_i)$ calibrated by $U_1$, and $\Delta(z_i)=\min\Delta$ for all
$i$ by continuity and periodicity. The closure $Y$ of the $f$-orbit of
$(z_0\bmod1,U_1'(z_0))$ is a nonempty compact invariant subset of $\mathcal N(U_1)$, and
$\Delta\circ\pi=\min\Delta$ on $Y$ by continuity. By (ii), $Y$ meets $Z$, so
$\min\Delta=\kappa$. In the same way, at a point of $\max\Delta$ a backward sequence calibrated
by $U_2$ satisfies $\Delta(x_{i+1})-\Delta(x_i)\le0$, hence $\Delta\equiv\max\Delta$ along
it, and we get $\max\Delta=\kappa$. For forward solutions we use forward calibrated sequences:
along those of $U_1$, $\Delta$ is nondecreasing, so one starts at a point of $\max\Delta$;
along those of $U_2$ it is nonincreasing, and one starts at a point of $\min\Delta$.
\end{proof}

\begin{proposition}[irrational classes]\label{prop:tw-irrational}
If\/ $\rot(c)\notin\Q$, there is a unique minimal set $\cM_c$ of $f$ contained in
$\mathcal N(U)$ for every solution $U$ of class $c$; more precisely, each $\mathcal N(U)$
contains exactly one minimal set of $f$, and it is the same set $\cM_c$ for all solutions.
Any two backward solutions of class $c$ differ by a constant, and so do any two forward
solutions.
\end{proposition}

\begin{proof}
Let $U$ be a solution. The projection $\mathcal N(U)\to\T$ is injective and continuous on a
compact set, hence a homeomorphism onto its image $\bar P_U=P_U/\Z$, and it conjugates
$f|_{\mathcal N(U)}$ to $\bar g_U|_{\bar P_U}$. Minimal sets of $f$ in $\mathcal N(U)$
correspond to minimal sets of $\bar g_U$ in $\bar P_U$, which are minimal sets of
$\bar g_U$. By Lemma~\ref{lem:tw-minimal} there is exactly one. If $U'$ is another solution,
let $\mu$ be a measure supported in $\mathcal N(U)$ (Lemma~\ref{lem:tw-measures}\,(b)); its
support lies also in $\mathcal N(U')$ and contains a minimal set, which is therefore the
minimal set of both. Call it $\cM_c$.

Let $U_1,U_2$ be two backward or two forward solutions, and $Z=\cM_c$. The orbit of a point
of $\cM_c$ projects to a sequence calibrated by both (the point lies in $\mathcal N(U_1)$ and
in $\mathcal N(U_2)$, and in each case the sequence is the projection of its $F$-orbit). Along
a sequence calibrated by both, $U_1(x_{i+1})-U_1(x_i)=U_2(x_{i+1})-U_2(x_i)$, so $U_1-U_2$ is
constant along the orbit; every orbit in $\cM_c$ is dense in $\cM_c$, so $U_1-U_2$ is
constant on the first coordinates of $\cM_c$. Every nonempty compact invariant subset of
$\mathcal N(U_j)$ contains a minimal set, which is $\cM_c$. Lemma~\ref{lem:tw-core} applies.
\end{proof}

A sequence $(x_i)_{i\in\Z}$ is \emph{periodic of type $(m,q)$}, $m\in\Z$, $q\ge1$, if
$x_{i+q}=x_i+m$ for all $i$; for such a sequence put
$W_{m,q}(x)=\sum_{0\le i<q}L(x_i,x_{i+1})$. An orbit $(x_i,p_i)$ of $F$ is periodic of type
$(m,q)$ if $(x_i)$ is; then also $p_{i+q}=p_i$, since $p_i=-L_x(x_i,x_{i+1})$.

\begin{lemma}[periodic orbits]\label{lem:tw-periodic}
Let $\rot(c)=m/q$ in lowest terms, $q\ge1$. Then:
\begin{enumerate}[label=\textup{(\alph*)},leftmargin=*]
\item every $\mathcal N(U)$, $U$ a solution of class $c$, contains periodic orbits of type
$(m,q)$, and each of them has exactly $q$ points on the cylinder;
\item $W_{m,q}=mc-q\aM(c)$ on every periodic sequence of type $(m,q)$ calibrated by a
function $U\in\mathcal U_c$ with \eqref{eq:tw-K}, and this is the minimum of $W_{m,q}$ over
all periodic sequences of type $(m,q)$;
\item every minimizer of $W_{m,q}$ is calibrated by every function $U\in\mathcal U_c$ with
\eqref{eq:tw-K}, in particular by every solution of class $c$; its orbit
$(x_i,-L_x(x_i,x_{i+1}))$ lies in every $\mathcal N(U)$.
\end{enumerate}
Thus the set of periodic sequences of type $(m,q)$ calibrated by a solution of class $c$ is
the set of minimizers of $W_{m,q}$; it depends neither on the solution nor on the class $c$
with $\rot(c)=m/q$.
\end{lemma}

\begin{proof}
(a) Let $G=g_U^q-m$. Take $x\in P_U$; by Lemma~\ref{lem:tw-rotnum}\,(c), $G^k(x)$ converges to
a fixed point $x^*$ of $G$, which lies in $P_U$ because $P_U$ is closed and $G(P_U)=P_U$. Let
$(x_i)$ be the calibrated sequence through $x_0=x^*$. The sequence $(x_{i+q}-m)$ is
calibrated and passes through $x_q-m=G(x^*)=x^*$, so it coincides with $(x_i)$
(Proposition~\ref{prop:tw-order}\,(a)), i.e.\ $(x_i)$ is periodic of type $(m,q)$. If
$x_j=x_i+k$ with $i<j<i+q$ and $k\in\Z$, the same argument shows that $(x_i)$ is periodic of
type $(k,j-i)$, and Lemma~\ref{lem:tw-rotnum}\,(b) gives $k/(j-i)=m/q$, impossible since
$0<j-i<q$ and $m/q$ is in lowest terms. So the $q$ points $x_0,\dots,x_{q-1}$ are distinct
modulo $1$.

(b) For a calibrated periodic sequence,
$W_{m,q}=\sum_{i<q}[U(x_{i+1})-U(x_i)-\aM(c)]=U(x_q)-U(x_0)-q\aM(c)=mc-q\aM(c)$. For any
periodic sequence $(y_i)$ of type $(m,q)$, \eqref{eq:tw-K} gives in the same way
$W_{m,q}(y)\ge mc-q\aM(c)$. By (a) the value is attained.

(c) If $W_{m,q}(y)=mc-q\aM(c)$, then the $q$ nonpositive numbers
$U(y_{i+1})-U(y_i)-\aM(c)-L(y_i,y_{i+1})$, $0\le i<q$, have sum zero, so all vanish, and by
periodicity of the sequence and of $L$ this holds for all $i$. The orbit statement follows
from Lemma~\ref{lem:tw-calibrated}\,(a). The final assertion is a restatement of (b) and (c),
since $W_{m,q}$ does not involve $c$.
\end{proof}

\begin{definition}\label{def:tw-U}
Let $m/q$ be in lowest terms and a value of\/ $\rot$; by Lemma~\ref{lem:tw-periodic},
$W_{m,q}$ attains its minimum over the periodic sequences of type $(m,q)$. Hypothesis
$(\mathrm U_{m/q})$: all minimizers of $W_{m,q}$ are obtained from one of them, $(x_i)$, by
shifts of the index and integer translations. Then the orbit of $f$ through
$(x_0\bmod1,-L_x(x_0,x_1))$ consists of $q$ points; it is called the
\emph{minimizing cycle of type $m/q$} and denoted by $\mathfrak o_{m/q}$. Its \emph{lift}
$\tilde{\mathfrak o}_{m/q}\subset\R^2$ is the set of the points $(x_i+k,p_i)$, $i,k\in\Z$, and
the \emph{lifted projection} is $\Xi_{m/q}=\{x_i+k\}\subset\R$.
\end{definition}

The cycle has $q$ points by Lemma~\ref{lem:tw-periodic}\,(a),(c): if\/ $\rot(c)=m/q$, a
minimizer is calibrated by every solution of class $c$, so its orbit lies in $\mathcal N(U)$.
The hypothesis is used below only for values $m/q$ of\/ $\rot$. The set $\Xi_{m/q}$ is closed
and discrete, $\Xi_{m/q}+1=\Xi_{m/q}$, and it has exactly $q$ points in every interval
$[x,x+1)$.

\begin{proposition}[rational classes]\label{prop:tw-rational}
Assume $(\mathrm U_{m/q})$ and $\rot(c)=m/q$. Then any two backward solutions of class $c$
differ by a constant, and so do any two forward solutions. Every nonempty compact
$f$-invariant subset of\/ $\mathcal N(U)$, $U$ a solution of class $c$, contains
$\mathfrak o_{m/q}$, and a periodic sequence of type $(m,q)$ calibrated by $U$ has its points
in $\Xi_{m/q}$.
\end{proposition}

\begin{proof}
By Lemma~\ref{lem:tw-periodic}\,(c) and $(\mathrm U_{m/q})$, the periodic sequences of type
$(m,q)$ calibrated by a solution are the translates and shifts of one sequence, so their points
lie in $\Xi_{m/q}$, and $\mathfrak o_{m/q}\subset\mathcal N(U)$ for every solution $U$. Let
$Y\subset\mathcal N(U)$ be nonempty, compact and invariant, and let $P_Y\subset P_U$ be the
set of the lifts of the first coordinates of its points; it is closed and $g_U(P_Y)=P_Y$.
For $x\in P_Y$, $G^k(x)$ converges to a fixed point $x^*\in P_Y$ of $G=g_U^q-m$; as in the
proof
of Lemma~\ref{lem:tw-periodic}\,(a), the sequence through $x^*$ is periodic of type $(m,q)$, so
$x^*\in\Xi_{m/q}$ and the point of $Y$ over $x^*$ lies in $\mathfrak o_{m/q}$; by invariance
$\mathfrak o_{m/q}\subset Y$. The cycle is a single orbit calibrated by every solution, so the
difference of two solutions is constant on $\Xi_{m/q}$. Lemma~\ref{lem:tw-core} with
$Z=\mathfrak o_{m/q}$ gives the first assertion.
\end{proof}

\begin{proposition}[continuity in the class]\label{prop:tw-continuity}
Let $\mathsf C$ be an open interval of classes such that for every $c\in\mathsf C$ either
$\rot(c)\notin\Q$ or $(\mathrm U_{\rot(c)})$ holds. Then for $c\in\mathsf C$ the backward
solution $U^-_c$ and the forward solution $U^+_c$ normalized by $U(0)=0$ are unique, and
the maps $(c,x)\mapsto U^\pm_c(x)$ are continuous on $\mathsf C\times\R$.
\end{proposition}

\begin{proof}
The uniqueness follows from Propositions~\ref{prop:tw-irrational}
and~\ref{prop:tw-rational}. Let
$c_n\to c$ in $\mathsf C$. By Lemma~\ref{lem:tw-limit} every subsequence of $(U^-_{c_n})$ has a
further subsequence converging uniformly on compact sets to a backward solution of class $c$
vanishing at $0$, which is $U^-_c$. Hence $U^-_{c_n}\to U^-_c$ uniformly on compact sets. If
also $x_n\to x$, then $|U^-_{c_n}(x_n)-U^-_c(x)|\le(B+\sup|c_n|)|x_n-x|+
|U^-_{c_n}(x)-U^-_c(x)|\to0$. The same for $U^+$.
\end{proof}

\subsection{Rational plateaux and anchors}\label{ss:tw-plateau}

\begin{proposition}[rational plateaux]\label{prop:tw-plateau}
Let $\rot(c_0)=m/q$ in lowest terms, assume $(\mathrm U_{m/q})$, and assume that $\rot$ takes
values smaller and larger than $m/q$. Let $\Xi=\Xi_{m/q}$ and $G=F^q-(m,0)$. Then:
\begin{enumerate}[label=\textup{(\alph*)},leftmargin=*]
\item $\{c:\rot(c)=m/q\}=[c_-,c_+]$ with $c_-<c_+$ \textup{(}the \emph{plateau} of
$m/q$\textup{)};
\item for every $c\in[c_-,c_+]$, $\mathfrak o_{m/q}$ is calibrated by every solution of class
$c$, i.e.\ $\mathfrak o_{m/q}\subset\mathcal N(U)$;
\item for every $c\in(c_-,c_+)$ \textup{(}an \emph{interior class}\textup{)} and every solution
$U$ of class $c$: $\mathcal N(U)=\mathfrak o_{m/q}$, and every calibrated half-orbit
$(x_i,p_i)$ of\/ $U$ is asymptotic to an orbit of the cycle: there is
$\zeta\in\tilde{\mathfrak o}_{m/q}$ with $|(x_i,p_i)-F^i(\zeta)|\to0$ as $i\to-\infty$
\textup{(}backward half-orbits\textup{)}, respectively $i\to+\infty$ \textup{(}forward
ones\textup{)};
\item let $\xi<\xi'$ be neighbouring points of\/ $\Xi$, and let $\zeta,\zeta'$ be the points
of\/ $\tilde{\mathfrak o}_{m/q}$ over them. For every solution $U$ of class $c_+$ there is a
bi-infinite sequence $(y_i)$ calibrated by $U$ such that $\xi<y_{kq}-km<\xi'$ for all
$k\in\Z$, the sequence $y_{kq}-km$ is strictly increasing in $k$, and, with
$z=(y_0,U'(y_0))$, $G^k(z)\to\zeta$ as $k\to-\infty$ and $G^k(z)\to\zeta'$ as $k\to+\infty$
\textup{(}an \emph{increasing connection of neighbouring phases}\textup{)}. For every solution
of class $c_-$ there is in the same sense a \emph{decreasing} connection, with $y_{kq}-km$
strictly decreasing, $G^k(z)\to\zeta'$ as $k\to-\infty$ and $G^k(z)\to\zeta$ as $k\to+\infty$.
\end{enumerate}
\end{proposition}

\begin{remark}\label{rem:tw-plateau}
The proofs of (b) and (c) below do not use the assumption that $\rot$ takes values on both
sides of $m/q$: under $(\mathrm U_{m/q})$, (b) holds on the closed interval
$\rot^{-1}(m/q)$ and (c) at every interior point of it, even if this interval is unbounded.
\end{remark}

\begin{proof}
Since $\rot$ is continuous and nondecreasing (Proposition~\ref{prop:tw-alpha}),
$\rot^{-1}(m/q)$ is a closed interval; it is bounded under our assumption, so it equals
$[c_-,c_+]$ with $c_-\le c_+$. Statement (b) is Lemma~\ref{lem:tw-periodic}\,(c). For a
solution $U$ of a class $c$ of the plateau put $G_U=g_U^q-m$. Since the sequences of the cycle
are calibrated by $U$, $G_U$ fixes every point of $\Xi$; it is increasing, so it maps each
interval between neighbouring points of $\Xi$ onto itself. By
Proposition~\ref{prop:tw-rational}, a fixed point of $G_U$ in $P_U$ lies in $\Xi$.

\emph{Step 1: connections at $c_+$.} Let $U$ be a backward solution of class $c_+$, and
$\xi<\mu_0<\xi'$. Since $\rot$ takes values larger than $m/q$ and is nondecreasing, there are
$c_n\downarrow c_+$ with $\rot_n:=\rot(c_n)>m/q$. Let $U_n$ be backward solutions of class
$c_n$ with $U_n(0)=0$, and $(x^n_i)$ bi-infinite sequences calibrated by $U_n$. By
Proposition~\ref{prop:tw-order}\,(c), applied to the shifted sequences,
$|x^n_{(k+1)q}-x^n_{kq}-q\rot_n|\le1$ and
$|x^n_{kq}-km-x^n_0-k(q\rot_n-m)|\le1$; since $q\rot_n-m>0$, the numbers $z_k=x^n_{kq}-km$ tend
to $\pm\infty$ as $k\to\pm\infty$. Let $k_n$ be the largest $k$ with $z_k\le\mu_0$ and put
$y^n_i=x^n_{i+k_nq}-k_nm$. These sequences are calibrated by $U_n$, and
$y^n_0\le\mu_0<y^n_q-m\le y^n_0+q\rot_n-m+1$; as $\rot_n\to m/q$, $y^n_0\in[\mu_0-2,\mu_0]$ for
large $n$. By \eqref{eq:tw-linkbound} and the boundedness of $v_{c_n}$, each $(y^n_i)_n$ is
bounded. By Lemma~\ref{lem:tw-limit} and a diagonal argument, along a subsequence $U_n\to V$,
a backward solution of class $c_+$, and $y^n_i\to y_i$ for all $i$, with $(y_i)$ calibrated by
$V$ and $y_0\le\mu_0\le y_q-m$. By Proposition~\ref{prop:tw-rational}, $V-U$ is constant, so
$(y_i)$ is calibrated by $U$, $y_0\in P_U$ and $G_U(y_0)=y_q-m$.

If $y_0\in\Xi$, then $G_U(y_0)=y_0$, so $y_0=\mu_0\notin\Xi$, a contradiction. If $y_0<\xi$,
then $G_U(y_0)<G_U(\xi)=\xi<\mu_0$; if $y_0\ge\xi'$, then $y_0>\mu_0$; both are impossible.
Hence $\xi<y_0<\xi'$. If $G_U(y_0)=y_0$, then $y_0\in\Xi$; so $G_U(y_0)>y_0$. Then the
sequence $G_U^k(y_0)=y_{kq}-km$ is strictly increasing and stays in $(\xi,\xi')$; by
Lemma~\ref{lem:tw-rotnum}\,(c) its limits as $k\to\pm\infty$ are fixed points of $G_U$;
they lie
in $P_U$ (a closed set), hence in $\Xi\cap[\xi,\xi']=\{\xi,\xi'\}$; so the limit is $\xi'$ as
$k\to+\infty$ and $\xi$ as $k\to-\infty$. Finally $G^k(z)=(G_U^k(y_0),U'(G_U^k(y_0)))$, and
the $K$-Lipschitz property of $U'$ on $P_U$ (Proposition~\ref{prop:tw-order}\,(a)) gives
$G^k(z)\to\zeta'$, respectively $\zeta$. For a forward solution $U$ of class $c_+$ the same
argument with forward solutions $U_n$ applies. At $c_-$ we take $c_n\uparrow c_-$ with
$\rot(c_n)<m/q$, so that $z_k\to\mp\infty$ as $k\to\pm\infty$, let $k_n$ be the largest $k$
with $z_k>\mu_0$, and obtain $y_0\ge\mu_0\ge G_U(y_0)$. As before, $y_0\notin\Xi$
\textup{(}otherwise $y_0=G_U(y_0)=\mu_0$\textup{)}, $\xi<y_0<\xi'$, and now $G_U(y_0)<y_0$;
the rest is symmetric. This proves (d).

\emph{Step 2: $c_-<c_+$.} Suppose $c_-=c_+=:c$ and let $U$ be a backward solution of class
$c$. By Step~1 there are bi-infinite sequences $(y_i)$, $(w_i)$ calibrated by $U$ such that
$G_U^k(y_0)\to\xi'$, $G_U^k(w_0)\to\xi$ as $k\to+\infty$ and $G_U^k(y_0)\to\xi$,
$G_U^k(w_0)\to\xi'$ as $k\to-\infty$. For large $k>0$, $G_U^k(y_0)>G_U^k(w_0)$, hence
$y_0>w_0$ since $G_U^k$ is increasing; for large $-k>0$, $G_U^k(y_0)<G_U^k(w_0)$, hence
$y_0<w_0$. This contradiction proves (a).

\emph{Step 3: $\mathcal N(U)=\mathfrak o_{m/q}$ for interior classes.} Let $c\in(c_-,c_+)$
and let $U_c$ be a solution of class $c$. Let $a\in[c_-,c_+]$ and let $U_a$ be any solution
of class $a$; put $\Delta=U_a-U_c$, so that $\Delta(x+1)=\Delta(x)+a-c$. Since $\aM'=m/q$ on
the plateau, $\aM(a)-\aM(c)=(m/q)(a-c)$. If $(x_i)$ is calibrated by $U_c$, then by
\eqref{eq:tw-K} for $U_a$,
\[
 \Delta(x_{i+1})-\Delta(x_i)\le\aM(a)-\aM(c),
\]
with equality if $(x_i)$ is calibrated also by $U_a$. Summing over $q$ links, for
$x\in P_{U_c}$,
\begin{equation}\label{eq:tw-Gdecr}
 \Delta(G_{U_c}(x))-\Delta(x)=\Delta(x_q)-\Delta(x_0)-m(a-c)\le q(\aM(a)-\aM(c))-m(a-c)=0 .
\end{equation}
Let $\nu(\xi)$ denote the right neighbour of $\xi\in\Xi$ and $D(\xi)=\Delta(\nu(\xi))
-\Delta(\xi)$. The map $g_{U_c}$ maps $\Xi$ onto $\Xi$ preserving the order, so
$\nu(g_{U_c}(\xi))=g_{U_c}(\nu(\xi))$; since the cycle is calibrated by $U_a$ and $U_c$,
$\Delta(g_{U_c}(\eta))=\Delta(\eta)+\aM(a)-\aM(c)$ for $\eta\in\Xi$, hence
$D(g_{U_c}(\xi))=D(\xi)$. Also $D(\xi+1)=D(\xi)$. Every point of $\Xi$ has the form
$g_{U_c}^i(x_0)+k$, where $x_0$ is a fixed point of $\Xi$, so $D$ is constant on $\Xi$. The
interval $[x_0,x_0+1]$ contains $q+1$ consecutive points of $\Xi$, from $x_0$ to
$x_0+1=\nu^q(x_0)$, so $qD=\Delta(x_0+1)-\Delta(x_0)=a-c$ and
\begin{equation}\label{eq:tw-D}
 \Delta(\xi')-\Delta(\xi)=\frac{a-c}q\qquad\text{for neighbouring }\xi<\xi'\text{ in }\Xi .
\end{equation}
Now let $(y_i)$ be a bi-infinite sequence calibrated by $U_c$ with $y_0\notin\Xi$, and let
$\xi<y_0<\xi'$ be the neighbouring points of $\Xi$ around $y_0$. As in Step~1,
$G_{U_c}(y_0)\neq y_0$, the sequence $G_{U_c}^k(y_0)$ is strictly monotone in $(\xi,\xi')$, and
its limits as $k\to\pm\infty$ are $\xi$ and $\xi'$. If it is increasing, \eqref{eq:tw-Gdecr}
and continuity give $\Delta(\xi')\le\Delta(y_0)\le\Delta(\xi)$; choosing $a\in(c,c_+]$ we
contradict \eqref{eq:tw-D}. If it is decreasing, we get $\Delta(\xi)\le\Delta(\xi')$, and
$a\in[c_-,c)$ gives a contradiction. Hence $P_{U_c}\subset\Xi$, and by (b)
$\mathcal N(U_c)=\mathfrak o_{m/q}$.

\emph{Step 4: half-orbits.} Let $(x_i,p_i)_{i\le0}$ be a backward calibrated half-orbit of
$U_c$; recall $p_i=-L_x(x_i,x_{i+1})$ for $i\le-1$. Let $\delta_0>0$ be the smallest distance
between distinct points of $\tilde{\mathfrak o}_{m/q}$ (a discrete set invariant under
translation by $(1,0)$ with finitely many points per period). First,
$\dist((x_i,p_i),\tilde{\mathfrak o}_{m/q})\to0$ as $i\to-\infty$: otherwise there are
$\eps>0$ and $i_n\to-\infty$ with distance at least $\eps$; translating by integers and
passing to a subsequence as in the existence step of Proposition~\ref{prop:tw-order}, the
shifted sequences converge to a bi-infinite calibrated sequence $(z_j)$, and
$(x_{i_n},p_{i_n})$ minus the translations converges to $(z_0,-L_x(z_0,z_1))=(z_0,U_c'(z_0))$,
which lies in $\tilde{\mathfrak o}_{m/q}$ by Step~3; a contradiction. Since $F$ is continuous
and commutes with the translation by $(1,0)$, and $\tilde{\mathfrak o}_{m/q}$ is invariant
under this translation with finitely many points in $[0,1)\times\R$, $F$ is uniformly
continuous on the closed $1$-neighbourhood of\/ $\tilde{\mathfrak o}_{m/q}$. Hence there is
$\eps\in(0,\min(1,\delta_0/3))$ such that $|w-w'|<\eps$ implies $|F(w)-F(w')|<\delta_0/3$ for
$w'\in\tilde{\mathfrak o}_{m/q}$.
Let $i_0\le-1$ be such that for $i\le i_0$ there is $\zeta_i\in\tilde{\mathfrak o}_{m/q}$ with
$|(x_i,p_i)-\zeta_i|<\eps$; $\zeta_i$ is unique since $2\eps<\delta_0$. For $i<i_0$,
$|F(\zeta_i)-\zeta_{i+1}|\le|F(\zeta_i)-F(x_i,p_i)|+|(x_{i+1},p_{i+1})-\zeta_{i+1}|<
2\delta_0/3$, and both points lie in $\tilde{\mathfrak o}_{m/q}$, so $F(\zeta_i)=\zeta_{i+1}$.
Hence $\zeta_i=F^i(\zeta)$ with $\zeta=F^{-i_0}(\zeta_{i_0})$, and, since the distance to
$\tilde{\mathfrak o}_{m/q}$ tends to $0$ and the nearest point is $\zeta_i$,
$|(x_i,p_i)-F^i(\zeta)|\to0$. Forward half-orbits are treated in the same way as
$i\to+\infty$.
\end{proof}

\begin{definition}\label{def:tw-anchor}
Assume $(\mathrm U_{m/q})$. For an interior class $c$ of the plateau of $m/q$ the cycle
$\mathfrak o_{m/q}$ is called the \emph{anchor} of $c$.
\end{definition}

By Remark~\ref{rem:tw-plateau} the definition makes sense, with the same properties, for every
interior point of $\rot^{-1}(m/q)$. The plateaux and the anchors are shown in
Figure~\ref{fig:plateaux}.

\input{figures/fig-plateaux}

\begin{proposition}[density of interior classes]\label{prop:tw-density}
Let $\mathsf C$ be an open interval of classes and assume $(\mathrm U_{m/q})$ for every
rational $m/q\in\rot(\mathsf C)$. Then $\rot$ is not constant and irrational on any open
subinterval of\/ $\mathsf C$. Consequently every open subinterval $\mathsf C'\subset\mathsf C$
contains an interior class of a rational plateau; moreover, unless $\rot$ is constant
\textup{(}and then rational\textup{)} on $\mathsf C'$, $\mathsf C'$ contains a rational plateau
$[c_-,c_+]$ with $c_-<c_+$ as a whole.
\end{proposition}

\begin{proof}
\emph{No irrational plateaux.} This part does not use $(\mathrm U_{m/q})$. Suppose that
$\rot\equiv\omega\notin\Q$ on an open interval containing $[b_1,b_2]$, $b_1<b_2$. Then
$\aM'=\omega$ there, and $\aM(b)=\aM(c)+(b-c)\omega$ for $b,c\in[b_1,b_2]$. Let
$c\in(b_1,b_2)$ and let $\mu$ be minimizing for $c$; then $\rot(\mu)=\omega$, and for
$b\in\{b_1,b_2\}$, $b\rot(\mu)-A(\mu)=\aM(c)+(b-c)\omega=\aM(b)$, so $\mu$ is minimizing for
$b_1$ and for $b_2$. Let $U_j$ be a backward solution of class $b_j$, $j=1,2$. By
Lemma~\ref{lem:tw-measures}\,(a), $\operatorname{supp}\mu\subset\mathcal N(U_1)\cap\mathcal
N(U_2)$; let
$M\subset\operatorname{supp}\mu$ be a minimal set, and $E\subset\R$ the set of the lifts of
the first
coordinates of $M$; it is nonempty, closed and $E+1=E$. Put $\Delta=U_2-U_1$, so that
$\Delta(x+1)=\Delta(x)+b_2-b_1$.

For $x\in E$ let $(x,p)$ be the lifted point of $M$ over $x$. Since $M\subset\mathcal N(U_j)$,
$U_j'(x)=p$ for $j=1,2$, and Lemma~\ref{lem:tw-calibrated}\,(a) gives
$|U_j(z)-U_j(x)-p(z-x)|\le K(z-x)^2/2$; hence
\begin{equation}\label{eq:tw-Q}
 |\Delta(z)-\Delta(x)|\le K(z-x)^2\qquad(x\in E,\ z\in\R).
\end{equation}
The map $g$ given on $E$ by $x_0\mapsto x_1$ along the orbits of $M$ is the restriction of
$g_{U_1}$ and of $g_{U_2}$; it maps $E$ onto $E$ increasingly, and, as in the proof of
Proposition~\ref{prop:tw-order}\,(b), maps every gap $(a,b)$ of $E$ (a component of
$\R\setminus E$) onto the gap $(g(a),g(b))$. The orbits of $M$ are calibrated by $U_1$ and
$U_2$, so $\Delta(g(x))=\Delta(x)+\aM(b_2)-\aM(b_1)$ for $x\in E$, and therefore
$\Delta(g^j(b))-\Delta(g^j(a))=\Delta(b)-\Delta(a)$ for all $j$. By
Lemma~\ref{lem:tw-minimal}\,(b), applied to $g_{U_1}$, the lengths of the gaps $g^j((a,b))$
tend
to $0$, and \eqref{eq:tw-Q} with $x=g^j(a)$, $z=g^j(b)$ gives $\Delta(b)=\Delta(a)$.

Define $\Psi=\Delta$ on $E$, and $\Psi=\Delta(a)=\Delta(b)$ on each gap $(a,b)$. We claim
$|\Psi(z)-\Psi(x)|\le K(z-x)^2$ for all $x<z$. Let $x^*=x$ if $x\in E$ and $x^*=b$ if $x$
lies in a gap $(a,b)$; let $z^*=z$ if $z\in E$ and $z^*=a'$ if $z$ lies in a gap $(a',b')$. If
$x,z$ lie in the same gap, $\Psi(z)=\Psi(x)$. Otherwise $x\le x^*\le z^*\le z$,
$x^*,z^*\in E$, $\Psi(x)=\Delta(x^*)$, $\Psi(z)=\Delta(z^*)$, and \eqref{eq:tw-Q} gives the
claim. By Lemma~\ref{lem:tw-lip} with $B'=0$, $\Psi$ is constant. But for $x\in E$,
$\Psi(x+1)-\Psi(x)=b_2-b_1\neq0$. This contradiction proves the first assertion.

\emph{Consequences.} Let $\mathsf C'\subset\mathsf C$ be an open interval. If $\rot$ is
constant on $\mathsf C'$, its value is a rational $m/q$ by the first part; then $\mathsf C'$
lies in the interval $\rot^{-1}(m/q)$, all points of $\mathsf C'$ are interior points of it,
and $(\mathrm U_{m/q})$ holds; these are interior classes of the plateau of $m/q$ in the sense
of Remark~\ref{rem:tw-plateau} (and of Proposition~\ref{prop:tw-plateau} if $\rot$ takes values
on both sides of $m/q$). Otherwise there are $c_1<c_2$ in $\mathsf C'$ with
$\rot(c_1)<\rot(c_2)$; choose a rational $m/q\in(\rot(c_1),\rot(c_2))$. Since $\rot$ is
continuous and nondecreasing, $\rot^{-1}(m/q)$ is a nonempty closed interval contained in
$(c_1,c_2)\subset\mathsf C'$, and $\rot$ takes values on both sides of $m/q$. Since
$m/q\in\rot(\mathsf C)$, $(\mathrm U_{m/q})$ holds, and Proposition~\ref{prop:tw-plateau}
shows that $\rot^{-1}(m/q)=[c_-,c_+]$ with $c_-<c_+$; its interior classes lie in
$\mathsf C'$.
\end{proof}

\subsection{Hyperbolicity}\label{ss:tw-hyperbolic}

\begin{proposition}[hyperbolicity of minimizing cycles]\label{prop:tw-hyperbolic}
Let $(x_i)$ be a minimizer of $W_{m,q}$ over the periodic sequences of type $(m,q)$, $q\ge1$,
and let $p_i=-L_x(x_i,x_{i+1})$. Then $(x_i,p_i)$ is a periodic orbit of $F$ of type $(m,q)$.
If\/ $1$ is not an eigenvalue of $D(F^q)(x_0,p_0)$, then
$\operatorname{tr}D(F^q)(x_0,p_0)>2$; thus the eigenvalues are $\lambda>1>\lambda^{-1}>0$, and
the cycle is hyperbolic with positive multipliers.
\end{proposition}

\begin{proof}
We regard $W=W_{m,q}$ as a $C^2$ function of $(x_0,\dots,x_{q-1})\in\R^q$, the sequence being
extended by $x_{i+q}=x_i+m$; all indices below are taken in $\Z$, and all coefficients are
$q$-periodic in $i$ by Lemma~\ref{lem:tw-step}\,(a). A variation $u\in\R^q$ is extended to a
$q$-periodic sequence. The variable $x_j$ enters $W$ through the links $(x_{j-1},x_j)$ and
$(x_j,x_{j+1})$ (for $q=1$ both are the same link $(x_0,x_0+m)$, entered through both
arguments), so $\partial W/\partial x_j=L_y(x_{j-1},x_j)+L_x(x_j,x_{j+1})$. At a minimizer
these derivatives vanish, so $p_j=L_y(x_{j-1},x_j)$ and $F(x_j,p_j)=(x_{j+1},p_{j+1})$; the
orbit is periodic of type $(m,q)$.

Put $a_i=L_{yy}(x_{i-1},x_i)+L_{xx}(x_i,x_{i+1})$ and $b_i=-L_{xy}(x_i,x_{i+1})>0$. The second
derivative of $W$ in the direction $u$ is
\[
 Q(u)=\sum_{i=0}^{q-1}\bigl[L_{xx}(x_i,x_{i+1})u_i^2+2L_{xy}(x_i,x_{i+1})u_iu_{i+1}
 +L_{yy}(x_i,x_{i+1})u_{i+1}^2\bigr]=\sum_{i=0}^{q-1}\bigl[a_iu_i^2-2b_iu_iu_{i+1}\bigr],
\]
where we used $\sum_{i=0}^{q-1}L_{yy}(x_i,x_{i+1})u_{i+1}^2=\sum_{i=0}^{q-1}
L_{yy}(x_{i-1},x_i)u_i^2$ (periodicity). For each $j$ there is exactly one
$i\in\{0,\dots,q-1\}$ with $i\equiv j$ and exactly one with $i+1\equiv j$ modulo $q$; hence
$\partial_{u_j}\sum_{i<q}b_iu_iu_{i+1}=b_ju_{j+1}+b_{j-1}u_{j-1}$, also for $q=1,2$. So
$Q(u)=\langle Hu,u\rangle$ with the symmetric $q\times q$ matrix $H$ given by
\[
 (Hu)_j=-b_{j-1}u_{j-1}+a_ju_j-b_ju_{j+1},\qquad 0\le j<q
\]
\textup{(}for $q=1$, $H=(a_0-2b_0)$; for $q=2$, the off-diagonal entries are
$-(b_0+b_1)$\textup{)}. Since $x$ is a minimizer, $H\ge0$.

For $t\in\R$ consider the Jacobi equation
\begin{equation}\label{eq:tw-jacobi}
 -b_{i-1}u_{i-1}+(a_i+t)u_i-b_iu_{i+1}=0,\qquad i\in\Z .
\end{equation}
Since $b_i\ne0$, its solutions are determined by $(u_0,u_1)$ and
$(u_i,u_{i+1})^T=A_i(t)(u_{i-1},u_i)^T$ with
\[
 A_i(t)=\begin{pmatrix}0&1\\-b_{i-1}/b_i&(a_i+t)/b_i\end{pmatrix},\qquad
 \det A_i(t)=\frac{b_{i-1}}{b_i}.
\]
Let $M(t)=A_q(t)\cdots A_1(t)$; it maps $(u_0,u_1)$ to $(u_q,u_{q+1})$ and
$\det M(t)=b_0/b_q=1$. A vector $(u_0,u_1)$ is fixed by $M(t)$ if and only if the
corresponding solution is $q$-periodic, and a $q$-periodic sequence solves
\eqref{eq:tw-jacobi} if and only if $(H+t)u=0$. Hence $1$ is an eigenvalue of $M(t)$ if and
only if $-t$ is an eigenvalue of $H$. Since $\det M(t)=1$, the characteristic polynomial of
$M(t)$ is $\lambda^2-\tau(t)\lambda+1$ with $\tau(t)=\operatorname{tr}M(t)$, and $1$ is an
eigenvalue if and only if $\tau(t)=2$.

\emph{Relation with $DF^q$.} Let $S_i(u_{i-1},u_i)=(u_i,\,-b_{i-1}u_{i-1}+L_{yy}(x_{i-1},x_i)
u_i)$; $\det S_i=b_{i-1}\ne0$. Linearizing $p=-L_x(x,y)$, $p'=L_y(x,y)$ at
$(x_i,x_{i+1})$, $DF(x_i,p_i)$ maps $(\delta x,\delta p)$ to $(\delta y,\delta p')$ where
$\delta p=-L_{xx}\delta x+b_i\delta y$ and $\delta p'=-b_i\delta x+L_{yy}\delta y$, the
derivatives of $L$ taken at $(x_i,x_{i+1})$. Let $(u_i)$ solve \eqref{eq:tw-jacobi} with $t=0$
and $(\delta x,\delta p)=S_i(u_{i-1},u_i)$. By the equation,
$-b_{i-1}u_{i-1}+L_{yy}(x_{i-1},x_i)u_i=-L_{xx}(x_i,x_{i+1})u_i+b_iu_{i+1}$, so
$\delta y=u_{i+1}$ and $\delta p'=-b_iu_i+L_{yy}(x_i,x_{i+1})u_{i+1}$, i.e.\
$DF(x_i,p_i)S_i=S_{i+1}A_i(0)$. By periodicity, $S_{q+1}=S_1$ and $DF(x_{i+q},p_{i+q})=
DF(x_i,p_i)$, so $D(F^q)(x_1,p_1)=S_1M(0)S_1^{-1}$. Moreover, by the chain rule,
\[
 D(F^q)(x_1,p_1)\,DF(x_0,p_0)=DF(x_q,p_q)\,D(F^q)(x_0,p_0)=DF(x_0,p_0)\,D(F^q)(x_0,p_0),
\]
so $D(F^q)(x_0,p_0)$ is conjugate to $M(0)$.

\emph{The trace.} If $1$ is not an eigenvalue of $D(F^q)(x_0,p_0)$, it is not an eigenvalue of
$M(0)$, so $0$ is not an eigenvalue of $H$, and $H$ is positive definite. Then $H+t$ is
positive definite for $t\ge0$, so $\tau(t)\ne2$ for all $t\ge0$. Each $A_i(t)$ equals
$t\,b_i^{-1}E+A_i(0)$ with $E=\bigl(\begin{smallmatrix}0&0\\0&1\end{smallmatrix}\bigr)$, and
$E^q=E$; hence $\tau$ is a polynomial of degree $q$ with leading coefficient
$\prod_{i=1}^qb_i^{-1}>0$, and $\tau(t)\to+\infty$ as $t\to+\infty$. By continuity
$\tau(t)>2$ for all $t\ge0$, in particular $\operatorname{tr}D(F^q)(x_0,p_0)=\tau(0)>2$. The
eigenvalues satisfy $\lambda+\lambda^{-1}=\tau(0)>2$, so they are real, positive and different
from $1$.
\end{proof}

\subsection{The barrier; connections inside the annulus; the full graph}
\label{ss:tw-barrier}

In this subsection $\mathsf C$ is an open interval of classes as in
Proposition~\ref{prop:tw-continuity}, and $U^\pm_c$, $c\in\mathsf C$, are the normalized
solutions. For $c\in\mathsf C$ let $Z_c=\cM_c$ if\/ $\rot(c)\notin\Q$ and
$Z_c=\mathfrak o_{\rot(c)}$ if\/ $\rot(c)\in\Q$. By the proofs of
Propositions~\ref{prop:tw-irrational} and~\ref{prop:tw-rational}, $Z_c$ lies in
$\mathcal N(U)$ for every solution $U$ of class $c$, its orbits project to sequences calibrated
by all solutions of class $c$, the difference of any two solutions of class $c$ is constant
on the first coordinates of $Z_c$, and every nonempty compact invariant subset of any
$\mathcal N(U)$ contains $Z_c$. (In the irrational case the constancy holds for any two
solutions, backward or forward, by the density argument of
Proposition~\ref{prop:tw-irrational}.)

\begin{lemma}[the barrier]\label{lem:tw-barrier}
For $c\in\mathsf C$ the function $U^-_c-U^+_c$ is $1$-periodic, and there is a constant
$\kappa_c$ such that $D_c=U^-_c-U^+_c-\kappa_c$ satisfies $D_c\ge0$, $\min D_c=0$, and
$D_c=0$ on the first coordinates of $Z_c$ \textup{(}the projection of\/ $\cM_c$ in the
irrational case, of\/ $\mathfrak o_{m/q}$ in the rational case\textup{)}.
\end{lemma}

\begin{proof}
Both functions lie in $\mathcal U_c$, so their difference is $1$-periodic. Let $\kappa_c$ be
its constant value on the first coordinates of $Z_c$. Fix $y$ and let $(x_i)_{i\le0}$ be
calibrated by $U^-_c$ with $x_0=y$. By calibration for $U^-_c$ and \eqref{eq:tw-K} for
$U^+_c$, $D_c(x_{i+1})\ge D_c(x_i)$. Hence $D_c(x_i)$ is nondecreasing in $i$ and has a limit
$\delta_\infty\le D_c(y)$ as $i\to-\infty$. As in the proof of Lemma~\ref{lem:tw-core}, a
subsequence of translated shifted sequences converges to a bi-infinite sequence $(z_j)$
calibrated by $U^-_c$ with $D_c(z_j)=\delta_\infty$ for all $j$; the closure of the orbit of
$(z_0\bmod1,(U^-_c)'(z_0))$ is a compact invariant subset of $\mathcal N(U^-_c)$ on which
$D_c\circ\pi=\delta_\infty$, and it contains $Z_c$, where $D_c=0$. So $\delta_\infty=0$ and
$D_c(y)\ge0$.
\end{proof}

\begin{proposition}[connection inside the annulus]\label{prop:tw-connection}
Let $c\in\mathsf C$ and suppose that $D_c(z_0)>0$ for some $z_0$. Then there is $\eps>0$ such
that for all classes $u,v$ with $|u-c|<\eps$, $|v-c|<\eps$ there is a sequence
$(x_i)_{i\in\Z}$ such that $(x_i)_{i\le0}$ is calibrated by $U^-_u$, $(x_i)_{i\ge0}$ is
calibrated by $U^+_v$, and $L_y(x_{-1},x_0)=-L_x(x_0,x_1)$. Hence, with
$p_i=L_y(x_{i-1},x_i)$, $(x_i,p_i)_{i\in\Z}$ is an orbit of $F$ whose past $(x_i,p_i)_{i\le0}$
is a backward calibrated half-orbit of class $u$ and whose future $(x_i,p_i)_{i\ge0}$ is a
forward calibrated half-orbit of class $v$, with the common end momentum $p_0$. If\/ $u$ and
$v$ satisfy the hypotheses of Proposition~\ref{prop:tw-local} for the same $h_\pm$, the whole
orbit lies strictly between the graphs of $h_-$ and $h_+$.
\end{proposition}

\begin{proof}
Let $\gamma=D_c(z_0)>0$ and $J=[z_0,z_0+1]$; then $D_c=\gamma$ at both end points of $J$ and
$\min_JD_c=0$ by periodicity. For $u,v\in\mathsf C$ put
$\Phi_{u,v}=U^-_u-U^+_v-\kappa_c$, so that $\Phi_{c,c}=D_c$. Choose $\eps_1>0$ with
$[c-\eps_1,c+\eps_1]\subset\mathsf C$. By Proposition~\ref{prop:tw-continuity} the maps
$(b,x)\mapsto U^\pm_b(x)$ are uniformly continuous on $[c-\eps_1,c+\eps_1]\times J$, so there
is $\eps\in(0,\eps_1]$ with $|\Phi_{u,v}-D_c|<\gamma/3$ on $J$ for $|u-c|,|v-c|<\eps$. Then
$\Phi_{u,v}>2\gamma/3$ at the end points of $J$ and $\min_J\Phi_{u,v}<\gamma/3$, so
$\Phi_{u,v}|_J$ attains its minimum at an interior point $x_0$ of $J$.

Let $(x_i)_{i\le0}$ be calibrated by $U^-_u$ and $(x_i)_{i\ge0}$ calibrated by $U^+_v$, both
with the given $x_0$ (Lemma~\ref{lem:tw-calibrated}\,(c)). By \eqref{eq:tw-K},
$U^-_u(z)\le U^-_u(x_{-1})+L(x_{-1},z)+\aM(u)$ and $U^+_v(z)\ge U^+_v(x_1)-L(z,x_1)-\aM(v)$,
with equalities at $z=x_0$. Hence the $C^2$ function
$\psi(z)=L(x_{-1},z)+L(z,x_1)+U^-_u(x_{-1})-U^+_v(x_1)+\aM(u)+\aM(v)-\kappa_c$ satisfies
$\psi\ge\Phi_{u,v}$ and $\psi(x_0)=\Phi_{u,v}(x_0)$. For $z\in J$,
$\psi(z)\ge\Phi_{u,v}(z)\ge\Phi_{u,v}(x_0)=\psi(x_0)$, so $x_0$ is an interior local minimum
of $\psi$ and $\psi'(x_0)=L_y(x_{-1},x_0)+L_x(x_0,x_1)=0$.

With $p_i=L_y(x_{i-1},x_i)$: for $i\le0$ these are the momenta of the backward calibrated
half-orbit (Lemma~\ref{lem:tw-calibrated}\,(c)); $p_0=-L_x(x_0,x_1)$ gives
$F(x_0,p_0)=(x_1,p_1)$; and for $i\ge1$, $p_i=-L_x(x_i,x_{i+1})$ by
Lemma~\ref{lem:tw-calibrated}\,(a), so $F(x_i,p_i)=(x_{i+1},p_{i+1})$. Thus $(x_i,p_i)$ is an
orbit, its future is the forward calibrated half-orbit of $U^+_v$ with end momentum $p_0$, and
its past is the backward one of $U^-_u$. The last assertion follows from
Proposition~\ref{prop:tw-local}, applied to both half-orbits including their end momenta.
\end{proof}

\begin{corollary}\label{cor:tw-connection}
If, in Proposition~\ref{prop:tw-connection}, $u$ and $v$ are interior classes of rational
plateaux, the orbit $(x_i,p_i)$ is asymptotic as $i\to-\infty$ to an orbit of the anchor of
$u$ and as $i\to+\infty$ to an orbit of the anchor of $v$: there are
$\zeta_-\in\tilde{\mathfrak o}_{\rot(u)}$ and $\zeta_+\in\tilde{\mathfrak o}_{\rot(v)}$ with
$|(x_i,p_i)-F^i(\zeta_\mp)|\to0$ as $i\to\mp\infty$.
\end{corollary}

\begin{proof}
Since $u,v\in\mathsf C$, $(\mathrm U_{\rot(u)})$ and $(\mathrm U_{\rot(v)})$ hold. Apply
Proposition~\ref{prop:tw-plateau}\,(c) (or Remark~\ref{rem:tw-plateau}) to the backward
calibrated half-orbit of class $u$ and to the forward one of class $v$.
\end{proof}

\begin{proposition}[the full graph]\label{prop:tw-graph}
Let $c\in\mathsf C$ and $D_c\equiv0$, and put $U=U^-_c$. Then $U$ is of class $C^1$, $w=U'$ is
$K$-Lipschitz, every $x\in\R$ is the point $x_0$ of a bi-infinite sequence calibrated by $U$,
the graph $\Gamma_c=\{(x,w(x))\}$ is invariant under $F$, and $\int_0^1w=c$.
\end{proposition}

\begin{proof}
We have $U=U^+_c+\kappa_c$, so $U$ is both a backward and a forward solution (the constant
does not affect \eqref{eq:tw-K} or the equalities). Fix $x_0\in\R$, and let $(x_i)_{i\le0}$
and $(x_i)_{i\ge0}$ be calibrated by $U$ with the given $x_0$
(Lemma~\ref{lem:tw-calibrated}\,(c)). Every link of $(x_i)_{i\in\Z}$ is calibrated by $U$,
so $(x_i)$ is a bi-infinite calibrated sequence, and by Lemma~\ref{lem:tw-calibrated}\,(a) $U$
is differentiable at $x_0$ with $|U(z)-U(x_0)-U'(x_0)(z-x_0)|\le K(z-x_0)^2/2$. Thus $U$ is
differentiable everywhere, and the computation in the proof of
Proposition~\ref{prop:tw-order}\,(a) gives $|U'(y)-U'(x)|\le K|y-x|$ for all $x,y$. We have
$P_U=\R$, and $F(x_0,w(x_0))=(x_1,w(x_1))$ by Lemma~\ref{lem:tw-calibrated}\,(a); so
$F(\Gamma_c)\subset\Gamma_c$, and the inverse shift gives $F^{-1}(\Gamma_c)\subset\Gamma_c$.
Finally $\int_0^1w=U(1)-U(0)=c$.
\end{proof}

\subsection{Position with respect to invariant graphs}\label{ss:tw-between}

\begin{lemma}[position with respect to invariant graphs]\label{lem:tw-between}
Let $h$ be continuous and $1$-periodic with invariant graph, $g_h$ the homeomorphism of
Lemma~\ref{lem:tw-regions}\,\textup{(b)}, and $\rot_h=\rot(g_h)$.
\begin{enumerate}[label=\textup{(\alph*)},leftmargin=*]
\item If\/ $p_0>h(x_0)$, the orbit $(x_i,p_i)=F^i(x_0,p_0)$ satisfies $p_i>h(x_i)$ for all
$i\in\Z$, $x_i\ge g_h^i(x_0)\ge x_0+i\rot_h-1$ for $i\ge0$, and
$x_i\le g_h^i(x_0)\le x_0+i\rot_h+1$ for $i\le0$; in particular its forward rotation number,
if it exists, is at least $\rot_h$. If\/ $p_0<h(x_0)$, then $p_i<h(x_i)$ for all $i$, and the
inequalities for $x_i$ are reversed: $x_i\le x_0+i\rot_h+1$ for $i\ge0$ and
$x_i\ge x_0+i\rot_h-1$ for $i\le0$.
\item Let $h_-,h_+$ be such functions with $\rot_{h_-}<\rot_{h_+}$. Every periodic orbit
$(x_i,p_i)$ of type $(m,q)$ with $\rot_{h_-}<m/q<\rot_{h_+}$ satisfies
$h_-(x_i)<p_i<h_+(x_i)$ for all $i$. If\/ $z\in\R^2$ and $F^{kq}(z)-(km,0)$ converges to a
point of the lifted orbit as $k\to+\infty$ or as $k\to-\infty$, then $z$ lies strictly between
the graphs. In particular, if the orbit is hyperbolic, its stable and unstable curves lie
strictly between the graphs.
\end{enumerate}
\end{lemma}

\begin{proof}
(a) The first assertion is Lemma~\ref{lem:tw-regions}\,(a). The function $y(x,p)$ is
strictly increasing in $p$ by Lemma~\ref{lem:tw-step}\,(b); hence $p_i>h(x_i)$ gives
$x_{i+1}=y(x_i,p_i)>y(x_i,h(x_i))=g_h(x_i)$. If $x_i\ge g_h^i(x_0)$, then
$x_{i+1}>g_h(x_i)\ge g_h^{i+1}(x_0)$; by induction $x_i\ge g_h^i(x_0)$ for $i\ge0$. If
$x_{i+1}\le g_h^{i+1}(x_0)$, then $x_i<g_h^{-1}(x_{i+1})\le g_h^i(x_0)$; by downward induction
$x_i\le g_h^i(x_0)$ for $i\le0$. The bounds by $x_0+i\rot_h\mp1$ are
Lemma~\ref{lem:tw-rotnum}\,(a). The case $p_0<h(x_0)$ is symmetric.

(b) Suppose $p_0>h_+(x_0)$. By (a), $km=x_{kq}-x_0\ge kq\rot_{h_+}-1$ for all $k\ge1$, so
$m/q\ge\rot_{h_+}$, a contradiction. If $p_0=h_+(x_0)$, the orbit lies on the graph of $h_+$,
so $x_i=g_{h_+}^i(x_0)$ and $g_{h_+}^q(x_0)=x_0+m$; by Lemma~\ref{lem:tw-rotnum}\,(b),
$\rot_{h_+}=m/q$, a contradiction. So $p_0<h_+(x_0)$, and the same holds at every point of the
orbit. The inequality $p_i>h_-(x_i)$ is proved in the same way. Let $z$ be as in the
statement, and suppose that $z$ lies in the closed set $\{p\ge h_+(x)\}$. This set is invariant
under $F^{\pm1}$ (Lemma~\ref{lem:tw-regions}\,(a)) and under the translations by $(k,0)$,
$k\in\Z$, so it contains $F^{kq}(z)-(km,0)$ for all $k$ and their limit, a point of the lifted
orbit; this contradicts what was just proved. The same argument applies to
$\{p\le h_-(x)\}$. The points of the stable (unstable) curve of a point $\zeta$ of a hyperbolic
periodic orbit of type $(m,q)$ satisfy $F^{kq}(z)-(km,0)\to\zeta$ as $k\to+\infty$
($k\to-\infty$).
\end{proof}

\section{Hyperbolic cycles, links and chains}\label{sec:chains}

This section is independent of the rest of the paper. It contains the facts on the dynamics
near hyperbolic periodic orbits which are used in Part~VI: the inclination lemma, the
transfer through a transverse heteroclinic link, the theorem that a chain of transfer pairs
is followed by one orbit, and long arcs of the invariant curves of a twist map. The
material is classical (the $\lambda$-lemma and the shadowing of transition chains); we give
complete proofs, because we need versions in which the flow is only local and the maps are
only of class $C^1$.

\subsection{Setting}\label{ss:ch-setting}
We recall the setting of Section~\ref{ss:dyn-chains}, in an abstract form. $\Lambda$ is a
manifold of class $C^2$ and of dimension $2m+1$, $m\ge1$, $X$ is a vector field of class
$C^1$ on $\Lambda$ without zeros, and $\phi^t$ is its local flow. A \emph{local section} is
an embedded $C^1$ submanifold $\Sigma\subset\Lambda$ of dimension $2m$ such that
$X(\sigma)\notin T_\sigma\Sigma$ for $\sigma\in\Sigma$. We assume that $(\Lambda,X)$ is a
regular energy level of a Hamiltonian of class $C^2$ on a symplectic manifold of dimension
$2m+2$, with the Hamiltonian vector field. \textup{(}In Part~VI, $\Lambda$ is the set of
the regular points of a level $\Lambda_{F,E}$, an open subset of the level which contains
the regular domains; see Section~\ref{ss:dyn-chains}.\textup{)} The only consequence of
this assumption used below is:
\begin{enumerate}[label=\textup{(S)},leftmargin=*]
\item\label{ch-S} for every local section $\Sigma$ there is a continuous nondegenerate
$2$-form $\omega$ on $\Sigma$ such that the first return map $T$ of $\Sigma$ to itself
satisfies $T^*\omega=\omega$ where it is defined.
\end{enumerate}
$\Reg\subset\Lambda$ is an open set. A \emph{cycle} in $\Reg$ is a periodic orbit of
$\phi^t$ contained in $\Reg$; it is \emph{hyperbolic} if the derivative of the return map
of a local section at its point has no eigenvalue on the unit circle (by
Lemma~\ref{lem:ch-data} this does not depend on the point and on the section). For a
hyperbolic cycle $\gamma$ and an open set $A\supset\gamma$, $W^s_A(\gamma)$ is the set of
the points $x\in A$ such that $\phi^t(x)$ is defined and belongs to $A$ for all $t\ge0$
and $\dist(\phi^t(x),\gamma)\to0$ as $t\to+\infty$; $W^u_A(\gamma)$ is defined in the same
way with $t\le0$ and $t\to-\infty$. For a hyperbolic cycle $\gamma\subset\Reg$ this defines
$W^s_\Reg(\gamma)$ and $W^u_\Reg(\gamma)$. A \emph{link} from $\gamma_1$ to $\gamma_2$ in
$\Reg$ is a point of $W^u_\Reg(\gamma_1)\cap W^s_\Reg(\gamma_2)$ at which these two sets are
transverse in the sense of Lemma~\ref{lem:ch-local}\textup{(c)}; the cycles may coincide. An
ordered pair $(\gamma_1,\gamma_2)$ of hyperbolic cycles in $\Reg$ is a \emph{transfer pair
in $\Reg$} if for every $y\in W^s_\Reg(\gamma_1)$ and every neighbourhood\/ $\mathcal V$ of
$y$ in $\Lambda$ we have $\mathcal V\cap W^s_\Reg(\gamma_2)\ne\varnothing$. A \emph{chain}
in $\Reg$ is a finite sequence $\gamma_0,\dots,\gamma_N$ of hyperbolic cycles in $\Reg$ such
that every pair $(\gamma_{i-1},\gamma_i)$ is a transfer pair in $\Reg$.

We fix a metric $\dist$ on $\Lambda$ inducing its topology and a continuous Riemannian
metric $|\cdot|$ on $T\Lambda$. If $C\subset\Lambda$ is compact and $\mathcal U\supset C$ is
open, there is $\eta>0$ with $\{q:\dist(q,C)<\eta\}\subset\mathcal U$: otherwise there are
$q_n\notin\mathcal U$, $c_n\in C$ with $\dist(q_n,c_n)<1/n$, a subsequence of $c_n$ converges
to some $c\in C$, so $q_n\to c\in\mathcal U$ along it, a contradiction. Hence
$\dist(\phi^t(x),\gamma)\to0$ if and only if for every open $\mathcal U\supset\gamma$ we have
$\phi^t(x)\in\mathcal U$ for all large $t$; so the sets $W^s_A(\gamma)$, $W^u_A(\gamma)$ do not
depend on the metric. Taking for $\mathcal U$ a neighbourhood of $\gamma$ with compact closure
we also see that for $x\in W^s_A(\gamma)$ the closure of $\{\phi^t(x):t\ge0\}$ is compact.

Since $\Lambda$ is of class $C^2$, the field $X$ is of class $C^1$ in every chart. By the
theorems on existence, uniqueness and differentiable dependence on initial conditions
\cite[Chapter~II and Chapter~V, \S\S2--3]{Hartman02}, \cite[Chapter~IV, \S2]{Lang99}, the set
$\mathcal D\subset\R\times\Lambda$ of the pairs $(t,x)$ for which $\phi^t(x)$ is defined is
open and $(t,x)\mapsto\phi^t(x)$ is of class $C^1$ on $\mathcal D$. For every $t$ the set
$\mathcal D_t=\{x:(t,x)\in\mathcal D\}$ is open, $\phi^t:\mathcal D_t\to\mathcal D_{-t}$ is a
$C^1$ diffeomorphism with inverse $\phi^{-t}$, $\phi^{t+t'}=\phi^t\circ\phi^{t'}$ where the
right-hand side is defined, $\partial_t\phi^t=X\circ\phi^t$, and
$D\phi^t(x)X(x)=X(\phi^t(x))$ (differentiate $\phi^{t'}(\phi^t(x))=\phi^t(\phi^{t'}(x))$
in $t'$ at $t'=0$).

\begin{lemma}[finite arcs]\label{lem:ch-arc}
Let $J\subset\R$ be a compact interval, $O\subset\Lambda$ an open set and $x\in\Lambda$ a
point such that $\phi^t(x)$ is defined and lies in $O$ for all $t\in J$. Then for every
$\eta>0$ there is an open neighbourhood\/ $\mathcal V$ of $x$ such that for all
$y\in\mathcal V$ and $t\in J$ the point $\phi^t(y)$ is defined, lies in $O$, and
$\dist(\phi^t(y),\phi^t(x))<\eta$.
\end{lemma}

\begin{proof}
Let $J'$ be the open interval of definition of $t\mapsto\phi^t(x)$. The set $\mathcal W$
of the $(t,y)\in\mathcal D\cap(J'\times\Lambda)$ with $\phi^t(y)\in O$ and
$\dist(\phi^t(y),\phi^t(x))<\eta$ is open and contains $J\times\{x\}$. For every $t\in J$
there are an open interval $I_t\ni t$ and an open set $\mathcal V_t\ni x$ with
$I_t\times\mathcal V_t\subset\mathcal W$. Finitely many $I_t$ cover $J$; the intersection
of the corresponding $\mathcal V_t$ is the required $\mathcal V$.
\end{proof}

Thus open conditions on a finite arc of an orbit persist under small changes of the initial
point. Applied with $J=\{t_i\}$ the lemma gives: if $\phi^{t_i}(x)\in\mathcal V_i$ for
finitely many times $t_i$ and open sets $\mathcal V_i$, the same holds near $x$.

\subsection{Hyperbolic fixed points}\label{ss:ch-fixed}
In this subsection $\Sigma$ is a manifold of class $C^1$ and of dimension $n$, $O,O'\subset
\Sigma$ are open, $T:O\to O'$ is a $C^1$ diffeomorphism and $z_0\in O$ is a fixed point of
$T$ such that $DT(z_0)$ has no eigenvalue on the unit circle. Let $\mathsf E^s$,
$\mathsf E^u\subset T_{z_0}\Sigma$ be the (real) sums of the generalized eigenspaces of
$DT(z_0)$ for the eigenvalues of modulus $<1$ and $>1$, $n_s$, $n_u$ their dimensions,
and $A$, $B$ the restrictions of $DT(z_0)$ to them. On $\mathsf E^s\times\mathsf E^u$ we use
the norm $|(s,u)|=\max(|s|,|u|)$, and we put
\[
 D^u_\rho=\{u\in\mathsf E^u:|u|<\rho\},\quad
 Q_r=\{(s,u):|s|\le r,|u|\le r\},\quad
 \mathring Q_r=\{(s,u):|s|<r,|u|<r\}.
\]

\begin{lemma}[adapted coordinates]\label{lem:ch-box}
There are norms on\/ $\mathsf E^s$ and\/ $\mathsf E^u$, numbers $0<a<1<b$, $\delta>0$,
$0<r_1<r_0$, and a $C^1$ diffeomorphism $\Psi$ from $\mathring Q_{r_0}$ onto an open subset of
$O\cap O'$ with $\Psi(0)=z_0$ and $D\Psi(0)(s,u)=s+u$, such that
\begin{equation}\label{eq:ch-constants}
 a+\delta<b,\qquad b+2\delta\le\|B^{-1}\|^{-1},
\end{equation}
$T$ and $T^{-1}$ map $\Psi(Q_{r_1})$ into $\Psi(\mathring Q_{r_0})$, and the map
$\hat T=\Psi^{-1}\circ T\circ\Psi=(S,U)$ satisfies on $Q_{r_1}$
\begin{equation}\label{eq:ch-box}
 S(0,u)=0,\quad U(s,0)=0,\quad \|S_s\|\le a,\quad \|S_u\|\le\delta,\quad
 \|U_s\|\le\delta,\quad \|U_u-B\|\le\delta .
\end{equation}
Moreover, for every $r\in(0,r_1]$:
\begin{enumerate}[label=\textup{(\alph*)},leftmargin=*]
\item For $\sigma=(s,u)\in Q_r$ we have $|s(\hat T\sigma)|\le a|s|$ and
$|u(\hat T\sigma)|\ge b|u|$, where $s(\cdot)$ and $u(\cdot)$ denote the two components of
a point; and $\hat T(s,0)=(S(s,0),0)$. For $|u|<r$ we have $\hat T^{-1}(0,u)=(0,u')$ with
$|u'|\le|u|/b$. Consequently, if $\hat T^k(\sigma)\in Q_r$ for all $k\ge0$, then $u=0$ and
$\hat T^k(\sigma)\to0$; if $\hat T^{-k}(\sigma)\in Q_r$ for all $k\ge0$, then $s=0$ and
$\hat T^{-k}(\sigma)\to0$.
\item \textup{(graph transform)} Let $0<\rho\le r$ and let $h:D^u_\rho\to\mathsf E^s$ be a
$C^1$ map with $|h|\le r$ and $\|Dh\|\le1$. Put $\rho'=\min(r,b\rho)$. There are $C^1$ maps
$\psi:D^u_{\rho'}\to D^u_\rho$ and $h':D^u_{\rho'}\to\mathsf E^s$ such that
$\hat T(h(\psi(v)),\psi(v))=(h'(v),v)$, $|\psi(v)|\le|v|/b$, $\sup|h'|\le a\sup|h|$ and
\[
 \|Dh'(v)\|\le\frac{a\|Dh(\psi(v))\|+\|S_u(h(\psi(v)),\psi(v))\|}{b}\le\frac{a+\delta}b<1 .
\]
\item For $|s|\le r$ the map $D\hat T(s,0)$ sends $(w_s,0)$ to $(S_sw_s,0)$, and the\/
$\mathsf E^u$-component of $D\hat T(s,0)(w_s,w_u)$ is $U_u w_u$, with $|U_uw_u|\ge b|w_u|$;
here $S_s,U_u$ are taken at $(s,0)$. For $|u|<r$ and $(0,u')=\hat T^{-1}(0,u)$ the map
$D\hat T^{-1}(0,u)$ sends $(0,w_u)$ to $(0,U_u^{-1}w_u)$, with $|U_u^{-1}w_u|\le|w_u|/b$,
and the\/ $\mathsf E^s$-component of $D\hat T^{-1}(0,u)(w_s,w_u)$ is $S_s^{-1}w_s$, with
$|S_s^{-1}w_s|\ge|w_s|/a$; here $S_s,U_u$ are taken at $(0,u')$.
\end{enumerate}
\end{lemma}

\begin{proof}
\emph{Norms and constants.} If $L$ is a linear map with spectral radius less than
$\lambda<1$, then $\|L^i\|\le C\mu^i$ for some $\mu<\lambda$ and some $C$, so the series
$|v|_*=\sum_{i\ge0}\lambda^{-i}|L^iv|$ converges, and it is a norm with
$|Lv|_*=\lambda(|v|_*-|v|)\le\lambda|v|_*$. Applying this to $A$ and
to $B^{-1}$ we obtain norms with $\|A\|<1$ and $\|B^{-1}\|<1$. Choose $a\in(\|A\|,1)$,
$b\in(1,\|B^{-1}\|^{-1})$, and then $\delta>0$ satisfying \eqref{eq:ch-constants}.

\emph{Local invariant manifolds.} Let $\kappa$ be a $C^1$ chart from a neighbourhood of
$z_0$ in $O\cap O'$ to $T_{z_0}\Sigma=\mathsf E^s\oplus\mathsf E^u$ with $\kappa(z_0)=0$ and
$D\kappa(z_0)=\id$, let $\tilde T=\kappa T\kappa^{-1}$, and let
$B_\beta=\{s+u:|s|<\beta,|u|<\beta\}$. By the stable manifold theorem for a hyperbolic fixed
point of a $C^1$ diffeomorphism \cite[Chapter~2, \S6]{PdM82} (see also
\cite[Theorem~6.2.8]{KH95}) there are $\beta>0$ and $C^1$ maps
$\varphi_s:\{|s|<\beta\}\to\mathsf E^u$, $\varphi_u:\{|u|<\beta\}\to\mathsf E^s$, vanishing
together with their derivatives at $0$, with values of norm $<\beta$, such that
\[
\begin{gathered}
 \{z\in B_\beta:\tilde T^k(z)\in B_\beta\ \forall k\ge0\}=\{s+\varphi_s(s):|s|<\beta\},\\
 \{z\in B_\beta:\tilde T^{-k}(z)\in B_\beta\ \forall k\ge0\}=\{\varphi_u(u)+u:|u|<\beta\}.
\end{gathered}
\]
(The theorem is stated there for a diffeomorphism of a manifold; its proof is local, and it
applies to $T$ after the nonlinear part of $\tilde T$ is cut off outside a small ball.) We
call these two sets $W^s_\beta$ and $W^u_\beta$; clearly $\tilde T(W^s_\beta)\subset
W^s_\beta$, and if $z\in W^u_\beta$ and $\tilde T(z)\in B_\beta$, then $\tilde T(z)\in
W^u_\beta$.

\emph{Straightening.} Put $\Psi(s,u)=\kappa^{-1}(s+\varphi_u(u)+u+\varphi_s(s))$. Then
$D\Psi(0)(s,u)=s+u$, so by the inverse function theorem there is $r_0\in(0,\beta)$ such that
$\Psi$ is a $C^1$ diffeomorphism of $\mathring Q_{r_0}$ onto an open subset of
$\kappa^{-1}(B_\beta)$. Choose $r_1\in(0,r_0)$ such that $T$ and $T^{-1}$ map
$\Psi(Q_{r_1})$ into $\Psi(\mathring Q_{r_0})\cap\kappa^{-1}(B_{r_0/2})$. Let $|s|\le r_1$.
Then $z=\kappa\Psi(s,0)=s+\varphi_s(s)\in W^s_\beta$, hence $\tilde T(z)\in W^s_\beta\cap
B_{r_0/2}$, i.e. $\tilde T(z)=s'+\varphi_s(s')$ with $|s'|<r_0/2$. Thus
$T(\Psi(s,0))=\Psi(s',0)$, and by the injectivity of $\Psi$ on $\mathring Q_{r_0}$,
$\hat T(s,0)=(s',0)$: $U(s,0)=0$. In the same way, for $|u|\le r_1$ the point
$z=\kappa\Psi(0,u)$ lies in $W^u_\beta$ and $\tilde T(z)\in B_{r_0/2}$, so $\tilde T(z)\in
W^u_\beta$, $\tilde T(z)=\varphi_u(u')+u'$ with $|u'|<r_0/2$, and $\hat T(0,u)=(0,u')$:
$S(0,u)=0$. Since $D\hat T(0)=\diag(A,B)$ and $\|A\|<a$, after decreasing $r_1$ the
inequalities of \eqref{eq:ch-box} hold on $Q_{r_1}$ by continuity.

\emph{Consequences of \eqref{eq:ch-constants}, \eqref{eq:ch-box}.} All mean value
estimates below use the convexity of $Q_r$. From
$\|U_u-B\|\le\delta$ we get $|U_uw|\ge(\|B^{-1}\|^{-1}-\delta)|w|\ge b|w|$, so $U_u$ is
invertible with $\|U_u^{-1}\|\le1/b$.

(a) For $\sigma=(s,u)\in Q_r$: $s(\hat T\sigma)=S(s,u)-S(0,u)$, so $|s(\hat T\sigma)|\le
a|s|$; and $u(\hat T\sigma)=U(s,u)-U(s,0)=Bu+\int_0^1(U_u(s,\theta u)-B)u\,d\theta$, so
$|u(\hat T\sigma)|\ge(\|B^{-1}\|^{-1}-\delta)|u|\ge b|u|$. The formula for $\hat T(s,0)$ is
$U(s,0)=0$. The statement on $\hat T^{-1}(0,u)$ follows from (b) with $h=0$, $\rho=r$: then
$h'=0$ because $S(0,\cdot)=0$, so $\hat T(0,\psi(u))=(0,u)$ and $\hat T^{-1}(0,u)=(0,\psi(u))$.
If $\hat T^k(\sigma)\in Q_r$ for all $k\ge0$, then $r\ge|u(\hat T^k\sigma)|\ge b^k|u|$, so
$u=0$, and then $\hat T^k(\sigma)=(s_k,0)$ with $|s_k|\le a^k|s|$. If $\hat T^{-k}(\sigma)
\in Q_r$ for all $k\ge0$, then $|s|\le a^k|s(\hat T^{-k}\sigma)|\le a^kr$, so $s=0$; the same
applies to every $\hat T^{-k}(\sigma)$, and then $|u(\hat T^{-k}\sigma)|\le b^{-k}|u|$.

(b) Let $V(u)=U(h(u),u)$ for $u\in D^u_\rho$; note $(h(u),u)\in Q_r$. Then $V(0)=U(h(0),0)
=0$ and $DV=U_sDh+U_u$, so $\|DV-B\|\le2\delta$ and, by the mean value inequality,
$|V(u)-V(u')|\ge(\|B^{-1}\|^{-1}-2\delta)|u-u'|\ge b|u-u'|$. In particular $V$ is injective
and $|V(u)|\ge b|u|$. Let $|v|<\rho'$ and $t=|v|/b$; then $t<\rho$. The map
$\Phi_v(u)=B^{-1}(v-V(u)+Bu)$ satisfies $|\Phi_v(u)|\le\|B^{-1}\|(|v|+2\delta|u|)\le
(bt+2\delta t)/(b+2\delta)=t$ for $|u|\le t$, and it is a contraction with constant
$2\delta\|B^{-1}\|<1$. Its fixed point $\psi(v)$, $|\psi(v)|\le t$, solves $V(\psi(v))=v$;
by injectivity it is the only solution in $D^u_\rho$. Since $\|DV-B\|\le2\delta<
\|B^{-1}\|^{-1}$, $DV$ is invertible, so $V$ is a local $C^1$ diffeomorphism; as $\psi$ is
a continuous (indeed $1/b$-Lipschitz) inverse of $V$, near every point it coincides with a
local inverse of $V$, hence $\psi$ is $C^1$ with $\|D\psi\|=\|DV(\psi)^{-1}\|\le1/b$. Put
$h'(v)=S(h(\psi(v)),\psi(v))$. Then $\hat T(h(\psi(v)),\psi(v))=(h'(v),V(\psi(v)))=(h'(v),v)$,
$|h'(v)|=|S(h(u),u)-S(0,u)|\le a|h(u)|$ with $u=\psi(v)$, and $Dh'=(S_sDh+S_u)D\psi$ gives
the estimate of $\|Dh'\|$; the last inequality is \eqref{eq:ch-constants}.

(c) At $(s,0)$ we have $U_s=0$ because $U(\cdot,0)=0$, so $D\hat T=\left(\begin{smallmatrix}
S_s&S_u\\0&U_u\end{smallmatrix}\right)$. At $(0,u')\in Q_r$ we have $S_u=0$ because
$S(0,\cdot)=0$, so $D\hat T(0,u')=\left(\begin{smallmatrix}S_s&0\\U_s&U_u\end{smallmatrix}
\right)$; this matrix is invertible, hence so is $S_s$, and $D\hat T^{-1}(0,u)=
\left(\begin{smallmatrix}S_s^{-1}&0\\-U_u^{-1}U_sS_s^{-1}&U_u^{-1}\end{smallmatrix}\right)$.
Finally $|w_s|=|S_sS_s^{-1}w_s|\le a|S_s^{-1}w_s|$.
\end{proof}

For $0<r\le r_1$ we put $W^s_{\mathrm{loc}}=\Psi(\{(s,0):|s|<r\})$ and
$W^u_{\mathrm{loc}}=\Psi(\{(0,u):|u|<r\})$; these are embedded $C^1$ discs of dimensions
$n_s$, $n_u$, tangent at $z_0$ to $\mathsf E^s$ and $\mathsf E^u$. An \emph{embedded $C^1$
disc} is the image of a $C^1$ embedding of an open ball.

\begin{lemma}[inclination lemma]\label{lem:ch-inclination}
Let $0<r\le r_1$, and let $\Delta\subset\Sigma$ be an embedded $C^1$ disc of dimension $n_u$
which meets $W^s_{\mathrm{loc}}$ at a point $p$ with $T_p\Delta\oplus T_pW^s_{\mathrm{loc}}=
T_p\Sigma$. Then for every $\eps>0$ there is $k_0$ such that for every $k\ge k_0$ there are a
subset $\Delta'\subset\Delta$ and a $C^1$ map $h:D^u_r\to\mathsf E^s$ with
\[
\begin{gathered}
 T^j(\Delta')\subset\Psi(Q_r)\ \ (0\le j\le k),\qquad
 T^k(\Delta')=\Psi(\{(h(u),u):u\in D^u_r\}),\\
 \sup|h|<\eps,\qquad\sup\|Dh\|<\eps .
\end{gathered}
\]
In particular, for every compact disc $B\subset W^u_{\mathrm{loc}}$ the set $T^k(\Delta')$
contains the disc $\Psi(\{(h(u),u):\Psi(0,u)\in B\})$, which is $\eps$-close to $B$ in the
$C^1$ topology of the coordinates $\Psi$. For $n=2m$, $n_s=n_u=m$ this is the inclination
lemma in the form used below.
\end{lemma}

\begin{proof}
We work in the coordinates $\Psi$ and write $\hat\Delta=\Psi^{-1}(\Delta\cap
\Psi(\mathring Q_{r_0}))$, $\hat p=\Psi^{-1}(p)=(s_0,0)$, $|s_0|<r$. By
Lemma~\ref{lem:ch-box}(a), $\hat p_j:=\hat T^j(\hat p)=(s_j,0)$ with $|s_j|\le a^j|s_0|<r$.

\emph{Slopes.} Since $T_{\hat p}\hat\Delta$ has dimension $n_u$ and meets $\mathsf E^s\times
\{0\}$ only at $0$, it is the graph $\{(L_0w,w)\}$ of a linear map $L_0:\mathsf E^u\to
\mathsf E^s$. By Lemma~\ref{lem:ch-box}(c), if $T_{\hat p_j}\hat T^j(\hat\Delta)$ is the graph
of $L_j$, then its image under $D\hat T(\hat p_j)$ is $\{(S_sL_jw+S_uw,U_uw)\}$, the graph of
$L_{j+1}=(S_sL_j+S_u)U_u^{-1}$, and $\|L_{j+1}\|\le(a\|L_j\|+\delta)/b$. Hence $\|L_j\|\le
(a/b)^j\|L_0\|+\delta/(b-a)$, and $\delta/(b-a)<1$ by \eqref{eq:ch-constants}. Fix $k_1$ with
$\|L_{k_1}\|<1$, and a neighbourhood $\Delta_1$ of $\hat p$ in $\hat\Delta$, which is an
embedded disc, such that $\hat T^j(\Delta_1)\subset\mathring Q_r$ for $0\le j\le k_1$
(finitely many conditions, open at $\hat p$). The set $\hat T^{k_1}(\Delta_1)$ is an
embedded $C^1$ disc through $\hat p_{k_1}$ whose tangent space there is the graph of
$L_{k_1}$; hence its projection to $\mathsf E^u$ has invertible derivative at $\hat
p_{k_1}$, and by the inverse function theorem there are $\rho_0\in(0,r]$ and a $C^1$ map
$h_0:D^u_{\rho_0}\to\mathsf E^s$ with $Dh_0(0)=L_{k_1}$, $h_0(0)=s_{k_1}$ and graph contained
in $\hat T^{k_1}(\Delta_1)$. Decreasing $\rho_0$ we get $\|Dh_0\|\le1$ and $|h_0|\le r$.

\emph{Graph transform.} Applying Lemma~\ref{lem:ch-box}(b) repeatedly we obtain $C^1$ maps
$h_j:D^u_{\rho_j}\to\mathsf E^s$, $\rho_{j+1}=\min(r,b\rho_j)$, with
$\operatorname{graph}h_{j+1}\subset\hat T(\operatorname{graph}h_j)$, $\hat T^{-1}(\operatorname
{graph}h_{j+1})\subset\operatorname{graph}h_j$, $\sup|h_j|\le a^jr$ and $\|Dh_j\|\le1$. Let
\[
 \omega(t)=\max\{\|S_u(s,u)\|:|s|\le t,\ |u|\le r\}.
\]
Since $S_u(0,u)=0$ and $S_u$ is uniformly continuous on $Q_r$, $\omega(t)\to0$ as $t\to0$.
As the points of $\operatorname{graph}h_j$ have $|s|\le a^jr$, Lemma~\ref{lem:ch-box}(b)
gives for $\ell_j=\sup\|Dh_j\|$
\[
 \ell_{j+1}\le\lambda\ell_j+c_j,\qquad \lambda=a/b<1,\quad c_j=\omega(a^jr)/b\to0 .
\]
Given $\eps>0$ choose $J$ with $a^Jr<\eps$ and $c_j\le(1-\lambda)\eps/2$ for $j\ge J$; then
$\ell_{J+i}\le\lambda^i\ell_J+\eps/2\le\lambda^i+\eps/2$ for $i\ge0$. Choose $J'$ with
$\rho_j=r$ for $j\ge J'$ (possible since $b>1$), and $i_0$ with $\lambda^{i_0}<\eps/2$. For
$j\ge j_0=\max(J',J+i_0)$ the map $h_j$ is defined on $D^u_r$ and $\sup|h_j|<\eps$,
$\sup\|Dh_j\|<\eps$.

Put $k_0=k_1+j_0$. For $k\ge k_0$ let $h=h_{k-k_1}$ and $\Delta'=\Psi(\hat T^{-k}
(\operatorname{graph}h))$; this is well defined because $\hat T^{-1}$ maps
$\operatorname{graph}h_{i+1}$ into $\operatorname{graph}h_i$ and $\hat T^{-k_1}$ maps
$\operatorname{graph}h_0$ into $\Delta_1$. Then $\Delta'\subset\Delta$, $T^k(\Delta')=
\Psi(\operatorname{graph}h)$, and $T^j(\Delta')\subset\Psi(Q_r)$ for $j\le k$, since
$\hat T^j(\Delta_1)\subset\mathring Q_r$ for $j\le k_1$ and $\operatorname{graph}h_i\subset
Q_r$.
\end{proof}

\begin{lemma}[persistence of transverse intersections]\label{lem:ch-persist}
Let $M$ be a $C^1$ manifold of dimension $n$, $W\subset M$ an embedded $C^1$ submanifold of
dimension $n-n_u$, $O_\Phi\subset\mathsf E^s\times\mathsf E^u$ an open set, $\Phi:O_\Phi\to M$
a $C^1$ map, $u_*\in\mathsf E^u$ and $\rho>0$ such that $\{0\}\times\{|u-u_*|\le\rho\}
\subset O_\Phi$, $w_*=\Phi(0,u_*)\in W$ and
$D_u\Phi(0,u_*)(\mathsf E^u)\oplus T_{w_*}W=T_{w_*}M$. Let $h_k:\{|u-u_*|<\rho\}\to\mathsf
E^s$ be $C^1$ maps with $\sup|h_k|+\sup\|Dh_k\|\to0$. Then for every $\rho'\in(0,\rho)$ and
every large $k$ there is $u_k$ with $|u_k-u_*|<\rho'$, $(h_k(u_k),u_k)\in O_\Phi$,
$\Phi(h_k(u_k),u_k)\in W$, such that the image of the derivative at $u_k$ of $u\mapsto
\Phi(h_k(u),u)$ is a complement of the tangent space of $W$ at $\Phi(h_k(u_k),u_k)$.
\end{lemma}

\begin{proof}
Let $\kappa=(\xi,y)$ be a chart of $M$ on a neighbourhood $V_W$ of $w_*$, with values in
$\R^{n-n_u}\times\R^{n_u}$, such that $\kappa(W\cap V_W)=\kappa(V_W)\cap\{y=0\}$. Choose
$\eta>0$ and $\rho_1\in(0,\rho')$ such that the compact set $C=\{|s|\le\eta\}\times
\{|u-u_*|\le\rho_1\}$ lies in $O_\Phi$ and $\Phi(C)\subset V_W$. Put $g=y\kappa\Phi$ on a
neighbourhood of $C$, $g_0(u)=g(0,u)$, and for $k$ so large that $\sup|h_k|\le\eta$,
$g_k(u)=g(h_k(u),u)$ for $|u-u_*|\le\rho_1$. Then $Dg_k(u)=D_sg(h_k(u),u)Dh_k(u)+
D_ug(h_k(u),u)$; since $g$ and $Dg$ are uniformly continuous on $C$, $g_k\to g_0$ and
$Dg_k\to Dg_0$ uniformly on $\{|u-u_*|\le\rho_1\}$. The kernel of $D(y\kappa)(w_*)$ is
$T_{w_*}W$, which is a complement of the image of $D_u\Phi(0,u_*)$; hence $Dg_0(u_*)$ is
injective, so invertible. Let $\mu=\|Dg_0(u_*)^{-1}\|$, choose $\rho_2\in(0,\rho_1]$ with
$\|Dg_0(u)-Dg_0(u_*)\|\le1/(4\mu)$ for $|u-u_*|\le\rho_2$, and let $k$ be so large that
$\|Dg_k-Dg_0\|\le1/(4\mu)$ and $|g_k(u_*)|\le\rho_2/(2\mu)$ (recall $g_0(u_*)=0$). The map
$u\mapsto u-Dg_0(u_*)^{-1}g_k(u)$ has derivative of norm $\le1/2$ on
$\{|u-u_*|\le\rho_2\}$ and moves $u_*$ by at most $\rho_2/2$, so it maps this ball into
itself and is a contraction. Its fixed point $u_k$ satisfies $g_k(u_k)=0$, that is
$\Phi(h_k(u_k),u_k)\in V_W$ and $y=0$ there, so $\Phi(h_k(u_k),u_k)\in W$. Moreover
$\|Dg_k(u_k)-Dg_0(u_*)\|\le1/(2\mu)$, so $Dg_k(u_k)$ is invertible; this means that the
$n_u$-dimensional image of the derivative of $u\mapsto\Phi(h_k(u),u)$ at $u_k$ meets the
kernel of $D(y\kappa)$, the tangent space of $W$, only at $0$, hence is a complement of it.
\end{proof}

\subsection{Hyperbolic cycles}\label{ss:ch-cycles}

\begin{lemma}[adapted data]\label{lem:ch-data}
Let $\gamma\subset\Reg$ be a hyperbolic cycle of minimal period $\tau_0$, $z_0\in\gamma$, and
$\Sigma_0$ a local section through $z_0$. After replacing $\Sigma_0$ by a smaller
neighbourhood of $z_0$ in $\Sigma_0$ there are $\eps_0\in(0,\tau_0/4)$, open neighbourhoods
$\Sigma_0'$, $\Sigma_0''$ of $z_0$ in $\Sigma_0$, a $C^1$ diffeomorphism $T:\Sigma_0'\to
\Sigma_0''$, a $C^1$ function $\tau:\Sigma_0'\to(\tau_0-\eps_0/4,\tau_0+\eps_0/4)$, a compact
neighbourhood $K\subset\Sigma_0'\cap\Sigma_0''$ of $z_0$ in $\Sigma_0$, a number $r$ with
$0<r\le r_1$, where $\Psi,a,b,\delta,r_1$ are given by Lemma~\textup{\ref{lem:ch-box}} for
$T$, and an open neighbourhood\/ $\mathcal U$ of $\gamma$, with the following properties,
where $Q=\Psi(Q_r)$ and $N=\Psi(\mathring Q_r)$:
\begin{enumerate}[label=\textup{(D\arabic*)},leftmargin=*]
\item\label{chD1} $F(t,\sigma)=\phi^t(\sigma)$ is defined on $(-\eps_0,\eps_0)\times\Sigma_0$
and is a $C^1$ diffeomorphism onto an open set $\mathcal B_0\subset\Reg$;
$\gamma\cap\Sigma_0=\{z_0\}$.
\item\label{chD2} For $\sigma\in\Sigma_0'$: $\phi^t(\sigma)$ is defined and lies in $\Reg$ for
$|t|\le\tau_0+\eps_0$, $T(\sigma)=\phi^{\tau(\sigma)}(\sigma)$, and $\phi^t(\sigma)\notin
\Sigma_0$ for $0<t<\tau(\sigma)$. For $\sigma\in\Sigma_0''$:
$T^{-1}(\sigma)=\phi^{-\tau(T^{-1}\sigma)}(\sigma)$.
\item\label{chD3} $DT(z_0)$ has no eigenvalue on the unit circle, and $n_s=n_u=m$. This holds
for every choice of $z_0\in\gamma$ and $\Sigma_0$.
\item\label{chD4} $Q\cup T(Q)\cup T^{-1}(Q)\subset K$.
\item\label{chD5} $\mathcal U\subset\Reg$, $K\cap\mathcal U\subset N$, and for every
$q\in\mathcal U$ there are $\theta_+,\theta_-\in(0,\tau_0+\eps_0)$ with
$\phi^{\theta_+}(q)\in N$ and $\phi^{-\theta_-}(q)\in N$.
\item\label{chD6} If $\sigma\in W^s_{\mathrm{loc}}$, then $T^k(\sigma)\in W^s_{\mathrm{loc}}$
for $k\ge0$, $T^k(\sigma)\to z_0$, and $\sigma\in W^s_\Reg(\gamma)$. If $\sigma\in
W^u_{\mathrm{loc}}$, then $T^{-k}(\sigma)\in W^u_{\mathrm{loc}}$ for $k\ge0$,
$T^{-k}(\sigma)\to z_0$, and $\sigma\in W^u_\Reg(\gamma)$.
\end{enumerate}
\end{lemma}

\begin{proof}
\ref{chD1} The derivative of $F$ at $(0,z_0)$ is $(c,w)\mapsto cX(z_0)+w$, which is invertible
because $X(z_0)\notin T_{z_0}\Sigma_0$. By the inverse function theorem $F$ is a $C^1$
diffeomorphism from a neighbourhood of $(0,z_0)$ in $\R\times\Sigma_0$ onto an open set, and
by continuity this neighbourhood can be taken inside $F^{-1}(\Reg)$. Hence for suitable
$\eps_0\in(0,\tau_0/4)$ and a neighbourhood of $z_0$ in $\Sigma_0$, which we call again
$\Sigma_0$, the restriction of $F$ to $(-\eps_0,\eps_0)\times\Sigma_0$ is a $C^1$
diffeomorphism onto an open set $\mathcal B_0\subset\Reg$; this persists when $\Sigma_0$ is
decreased. The set $C_1=\{\phi^t(z_0):\eps_0/2\le t\le\tau_0-\eps_0/2\}$ is compact and does
not contain $z_0$; decreasing $\Sigma_0$ we may assume that its closure
$\overline\Sigma_0$ is compact and disjoint from $C_1$. A point $\phi^t(z_0)$ with
$t\in(0,\eps_0/2)$ or $t\in(\tau_0-\eps_0/2,\tau_0)$ equals $F(t,z_0)$ or $F(t-\tau_0,z_0)$
with nonzero time, so it is not in $\Sigma_0=F(\{0\}\times\Sigma_0)$; thus
$\gamma\cap\Sigma_0=\{z_0\}$.

\ref{chD2} Write $F^{-1}=(\theta_B,\pi_B):\mathcal B_0\to(-\eps_0,\eps_0)\times\Sigma_0$. By
Lemma~\ref{lem:ch-arc} (applied to the arcs of $\gamma$) and continuity there is an open
neighbourhood $\Sigma_0^*$ of $z_0$ in $\Sigma_0$ such that for $\sigma\in\Sigma_0^*$:
$\phi^t(\sigma)$ is defined and in $\Reg$ for $|t|\le\tau_0+\eps_0$; $\phi^t(\sigma)\notin
\overline\Sigma_0$ for $\eps_0/2\le t\le\tau_0-\eps_0/2$; and $\phi^{\pm\tau_0}(\sigma)\in
F((-\eps_0/4,\eps_0/4)\times\Sigma_0)$. For $\sigma\in\Sigma_0^*$ put
$T(\sigma)=\pi_B(\phi^{\tau_0}(\sigma))$, $\tau(\sigma)=\tau_0-\theta_B(\phi^{\tau_0}
(\sigma))$, $T_-(\sigma)=\pi_B(\phi^{-\tau_0}(\sigma))$. These maps are $C^1$,
$|\tau-\tau_0|<\eps_0/4$, and $\phi^{\tau_0}(\sigma)=\phi^{\theta_B}(\pi_B)$ gives
$T(\sigma)=\phi^{\tau(\sigma)}(\sigma)$. If $\sigma,T(\sigma)\in\Sigma_0^*$, then
$\phi^{-\tau_0}(T(\sigma))=\phi^{\tau(\sigma)-\tau_0}(\sigma)=F(\tau(\sigma)-\tau_0,\sigma)$,
so $T_-(T(\sigma))=\sigma$; symmetrically $T(T_-(\sigma))=\sigma$ if $\sigma,T_-(\sigma)
\in\Sigma_0^*$. Let $\Sigma_0'=\{\sigma\in\Sigma_0^*:T(\sigma)\in\Sigma_0^*\}$ and
$\Sigma_0''=\{\sigma\in\Sigma_0^*:T_-(\sigma)\in\Sigma_0^*\}$. Then $T$ maps $\Sigma_0'$ into
$\Sigma_0''$, $T_-$ maps $\Sigma_0''$ into $\Sigma_0'$, and they are inverse to each other;
so $T:\Sigma_0'\to\Sigma_0''$ is a $C^1$ diffeomorphism. For $\sigma\in\Sigma_0'$ and
$0<t<\tau(\sigma)$ the point $\phi^t(\sigma)$ is not in $\Sigma_0$: for $t<\eps_0/2$ it is
$F(t,\sigma)$, for $t>\tau_0-\eps_0/2$ it is $F(t-\tau(\sigma),T(\sigma))$ with
$t-\tau(\sigma)\in(-3\eps_0/4,0)$, and otherwise it is outside $\overline\Sigma_0$. Thus $T$
is the first return map of $\Sigma_0$ on $\Sigma_0'$. Finally, for $\sigma\in\Sigma_0''$
the points $T^{-1}(\sigma)$ and $\phi^{-\tau(T^{-1}\sigma)}(\sigma)$ coincide by the
definition of $\tau$.

\ref{chD3} By \ref{ch-S}, $DT(z_0)$ preserves the nondegenerate skew form $\omega_0=\omega
(z_0)$. If $v,w\in\mathsf E^s$, then $\omega_0(v,w)=\omega_0(DT(z_0)^kv,DT(z_0)^kw)\to0$,
so $\mathsf E^s$ is isotropic and $n_s\le m$; in the same way (with $DT(z_0)^{-k}$)
$n_u\le m$; since $n_s+n_u=2m$, $n_s=n_u=m$. Let $z_1\in\gamma$ and let $\Sigma_1$ be
another local section through $z_1$, with data $T_1$, $\eps_1$, $F_1$, $\mathcal B_1$ as
above; let $z_1=\phi^{\theta_*}(z_0)$, $\theta_*\in[0,\tau_0)$. As in \ref{chD2}, the map
$\Pi(\sigma)=\pi_{B_1}(\phi^{\theta_*}(\sigma))$ is a $C^1$ diffeomorphism between
neighbourhoods of $z_0$ in $\Sigma_0$ and of $z_1$ in $\Sigma_1$, with
$\Pi(\sigma)=\phi^{\theta(\sigma)}(\sigma)$, $\theta(\sigma)\to\theta_*$ as $\sigma\to z_0$.
For $\sigma$ near $z_0$ the points $\Pi(T(\sigma))$ and $T_1(\Pi(\sigma))$ lie in
$\Sigma_1$ near $z_1$ and on the orbit of $\sigma$, at times which tend to
$\theta_*+\tau_0$ as $\sigma\to z_0$; so one is $\phi^{t'}$ of the other with $|t'|<\eps_1$,
and the injectivity of $F_1$ gives $t'=0$. Hence $\Pi\circ T=T_1\circ\Pi$ near $z_0$, and
$DT(z_0)$, $DT_1(z_1)$ are conjugate.

\ref{chD4} Let $K$ be a compact neighbourhood of $z_0$ in $\Sigma_0'\cap\Sigma_0''$. Apply
Lemma~\ref{lem:ch-box} to $T:\Sigma_0'\to\Sigma_0''$. As $r\to0$ the compact sets
$\Psi(Q_r)$ shrink to $z_0$, and $T(z_0)=z_0$; so \ref{chD4} holds for small $r$.

\ref{chD5} For $p\in\gamma$ choose $s_p\in[0,\tau_0)$ with $\phi^{s_p}(p)=\phi^{-\eps_0/2}
(z_0)$. This point lies in the open set $O_-=F((-\eps_0,0)\times N)$, so by
Lemma~\ref{lem:ch-arc} there is an open $P_p\ni p$ such that $\phi^{s_p}(q)\in O_-$ for
$q\in P_p$; then $\phi^{s_p}(q)=\phi^{t'}(\sigma)$ with $t'\in(-\eps_0,0)$, $\sigma\in N$,
and $\phi^{\theta_+}(q)=\sigma\in N$ with $\theta_+=s_p-t'\in(0,\tau_0+\eps_0)$. Finitely
many $P_p$ cover $\gamma$; let $P_+$ be their union. In the same way, with
$O_+=F((0,\eps_0)\times N)$, we obtain an open $P_-\supset\gamma$ for $\theta_-$. The set
$K\setminus N$ is compact and disjoint from $\gamma$ (because $\gamma\cap\Sigma_0=\{z_0\}
\subset N$), so its distance to $\gamma$ is positive. Let $\mathcal U=\{q:\dist(q,\gamma)<
\eta\}$ with $\eta$ smaller than this distance and so small that $\mathcal U\subset\Reg\cap
P_+\cap P_-$ (Section~\ref{ss:ch-setting}).

\ref{chD6} Let $\sigma=\Psi(s,0)\in W^s_{\mathrm{loc}}$. By Lemma~\ref{lem:ch-box}(a),
$\sigma_k=T^k(\sigma)=\Psi(s_k,0)$ with $|s_k|\le a^k|s|<r$, so $\sigma_k\in
W^s_{\mathrm{loc}}\subset N$ and $\sigma_k\to z_0$. Let $t_0=0$, $t_{k+1}=t_k+\tau(\sigma_k)$;
then $t_k\to\infty$. By \ref{chD2} $\phi^t(\sigma)$ is defined and in $\Reg$ for
$t\in[t_k,t_{k+1}]$, where it equals $\phi^{t-t_k}(\sigma_k)$; so this holds for all $t\ge0$.
The map $(t',\sigma')\mapsto\phi^{t'}(\sigma')$ is uniformly continuous on the compact set
$[0,\tau_0+\eps_0]\times K$, and $\phi^{t'}(z_0)\in\gamma$; hence
$\sup_{0\le t'\le\tau_0+\eps_0}\dist(\phi^{t'}(\sigma_k),\gamma)\to0$, i.e.
$\dist(\phi^t(\sigma),\gamma)\to0$. Thus $\sigma\in W^s_\Reg(\gamma)$. The second statement is
proved in the same way with $T^{-1}$, using the formula for $T^{-1}$ in \ref{chD2}.
\end{proof}

The properties \ref{chD1}--\ref{chD6} are symmetric: they remain true if $X$, $\phi^t$,
$T$, $W^s_{\mathrm{loc}}$, $W^u_{\mathrm{loc}}$ are replaced by $-X$, $\phi^{-t}$, $T^{-1}$,
$W^u_{\mathrm{loc}}$, $W^s_{\mathrm{loc}}$ (with the return time $\tau\circ T^{-1}$ of
$T^{-1}$). Lemma~\ref{lem:ch-box} itself is not symmetric as it stands, since $\hat T^{-1}$
may leave the box $Q_{r_1}$, on which the bounds \eqref{eq:ch-box} hold. But of this lemma
the proof of Lemma~\ref{lem:ch-local}(b) uses only the statement of (a) on $\hat T(s,0)$,
the last assertion of (a), on the orbits which stay in $Q_r$, and the first half of (c), on
$D\hat T(s,0)$; and their versions for $T^{-1}$, with the roles of the coordinates $s$ and
$u$ interchanged and with $(a,b)$ replaced by $(1/b,1/a)$, are stated in the lemma as well:
the statement of (a) on $\hat T^{-1}(0,u)$, the last assertion of (a), which covers both
directions of time, and the second half of (c), on $D\hat T^{-1}(0,u)$. Hence the proof of
Lemma~\ref{lem:ch-local}(b) applies to $-X$ as well.

\begin{lemma}[local structure]\label{lem:ch-local}
Let $\gamma\subset\Reg$ be a hyperbolic cycle, $z_0\in\gamma$, $\Sigma_0$ a local section
through $z_0$, and fix the data of Lemma~\textup{\ref{lem:ch-data}}.
\begin{enumerate}[label=\textup{(\alph*)},leftmargin=*]
\item $z_0$ is a hyperbolic fixed point of the return map $T$, whose stable and unstable
subspaces have dimension $m$. The sets $W^s_{\mathrm{loc}}$, $W^u_{\mathrm{loc}}$ are
embedded $C^1$ discs of dimension $m$ in $\Sigma_0$, tangent at $z_0$ to the stable and the
unstable subspace; $T(W^s_{\mathrm{loc}})\subset W^s_{\mathrm{loc}}$,
$T^{-1}(W^u_{\mathrm{loc}})\subset W^u_{\mathrm{loc}}$; a point $\sigma\in N$ with
$T^k(\sigma)\in N$ for all $k\ge0$ belongs to $W^s_{\mathrm{loc}}$, and a point $\sigma\in
N$ with $T^{-k}(\sigma)\in N$ for all $k\ge0$ belongs to $W^u_{\mathrm{loc}}$.
\item Let $x\in W^s_\Reg(\gamma)$, and let
\[
 E^s_x=\Bigl\{v\in T_x\Lambda:\ \sup_{t\ge0}|D\phi^t(x)v|<\infty\Bigr\};
\]
this linear subspace does not depend on the Riemannian metric. There is $t_x\ge0$ with
$\sigma_x=\phi^{t_x}(x)\in W^s_{\mathrm{loc}}$, and for every neighbourhood\/ $\mathcal V_0$
of $x$ there are an open neighbourhood\/ $\mathcal V\subset\mathcal V_0$ of $x$ and a subset
$W_x\subset\mathcal V$ such that:
\begin{enumerate}[label=\textup{(\roman*)},leftmargin=*]
\item $W_x$ is an embedded $C^1$ submanifold of\/ $\mathcal V$ of dimension $m+1$ which
contains $x$ and to which $X$ is tangent;
\item $W_x\subset W^s_\Reg(\gamma)$;
\item if $p\in\mathcal V$ and $\phi^t(p)$ is defined and lies in $\mathcal U$ for all $t\ge
t_x$, then $p\in W_x$;
\item $T_xW_x=E^s_x=D\phi^{t_x}(x)^{-1}\bigl(\R X(\sigma_x)\oplus T_{\sigma_x}
W^s_{\mathrm{loc}}\bigr)$; in particular $T_xW_x$ does not depend on the choices made.
\end{enumerate}
The same holds for $x\in W^u_\Reg(\gamma)$, with $t\le0$, $-X$, $T^{-1}$ and
$W^u_{\mathrm{loc}}$: there are $t^u_x\ge0$ with $\phi^{-t^u_x}(x)\in W^u_{\mathrm{loc}}$,
submanifolds $W^u_x$, and
\[
 E^u_x=\Bigl\{v:\sup_{t\le0}|D\phi^t(x)v|<\infty\Bigr\}=T_xW^u_x=D\phi^{t^u_x}(w)\bigl(\R X(w)
 \oplus T_wW^u_{\mathrm{loc}}\bigr),\qquad w=\phi^{-t^u_x}(x).
\]
We write $W^s_x=W_x$.
\item Let $\gamma_1,\gamma_2\subset\Reg$ be hyperbolic cycles and $x\in W^u_\Reg(\gamma_1)
\cap W^s_\Reg(\gamma_2)$. Then $\R X(x)\subset E^u_x\cap E^s_x$, and
$E^u_x+E^s_x=T_x\Lambda$ if and only if $E^u_x\cap E^s_x=\R X(x)$. The sets
$W^u_\Reg(\gamma_1)$, $W^s_\Reg(\gamma_2)$ are called \emph{transverse} at $x$ if
$E^u_x+E^s_x=T_x\Lambda$; thus $x$ is a link from $\gamma_1$ to $\gamma_2$ if and only if
$E^u_x+E^s_x=T_x\Lambda$. In this case, for any $W^u_x$, $W^s_x$ as in \textup{(b)} there
are $\eps'>0$ and a neighbourhood\/ $\mathcal V'$ of $x$ such that
$W^u_x\cap W^s_x\cap\mathcal V'\subset\{\phi^t(x):|t|<\eps'\}\subset W^u_x\cap W^s_x$.
\end{enumerate}
\end{lemma}

\begin{proof}
(a) This is \ref{chD3}, \ref{chD6}, the definition of $W^s_{\mathrm{loc}}$,
$W^u_{\mathrm{loc}}$ through the diffeomorphism $\Psi$ with $D\Psi(0)(s,u)=s+u$, and
Lemma~\ref{lem:ch-box}(a) (a point $\Psi(s,u)\in N$ with $u=0$ lies in
$W^s_{\mathrm{loc}}$).

(b) \emph{Independence of the metric.} The closure of $\{\phi^t(x):t\ge0\}$ is compact
(Section~\ref{ss:ch-setting}), and two continuous Riemannian metrics are uniformly
equivalent on a compact set.

\emph{The time $t_x$.} Since $\dist(\phi^t(x),\gamma)\to0$, there is $t'$ with $\phi^t(x)
\in\mathcal U$ for $t\ge t'$. By \ref{chD5} there is $\theta\in(0,\tau_0+\eps_0)$ with
$\sigma_x=\phi^{t'+\theta}(x)\in N$; put $t_x=t'+\theta$. Let $\sigma_0=\sigma_x$ and
suppose $\sigma_k\in N$; then $\sigma_{k+1}=T(\sigma_k)=\phi^{\tau(\sigma_k)}(\sigma_k)$ lies
in $T(Q)\subset K$ by \ref{chD4} and on the orbit of $x$ at a time $\ge t'$, hence in
$K\cap\mathcal U\subset N$ by \ref{chD5}. So $T^k(\sigma_x)\in N$ for all $k$, and
$\sigma_x\in W^s_{\mathrm{loc}}$ by (a).

\emph{The submanifold.} Let $M=F((-\eps_0,\eps_0)\times W^s_{\mathrm{loc}})$. As
$W^s_{\mathrm{loc}}$ is an embedded $C^1$ submanifold of $\Sigma_0$ of dimension $m$ and $F$
is a diffeomorphism, $M$ is an embedded $C^1$ submanifold of $\mathcal B_0$ of dimension
$m+1$; since $\partial_tF=X\circ F$, $X$ is tangent to $M$ and $T_\sigma M=\R X(\sigma)\oplus
T_\sigma W^s_{\mathrm{loc}}$ for $\sigma\in W^s_{\mathrm{loc}}$. Moreover $M\subset
W^s_\Reg(\gamma)$: a point $F(t,\sigma)$ with $t\ge0$ is on the forward orbit of $\sigma\in
W^s_\Reg(\gamma)$ (by \ref{chD6}), and for $t<0$ its orbit runs in $F([t,0]\times\{\sigma\})
\subset\mathcal B_0\subset\Reg$ up to $\sigma$. By Lemma~\ref{lem:ch-arc} there is an open
neighbourhood $\mathcal V\subset\mathcal V_0\cap\mathcal D_{t_x}$ of $x$ such that
$\phi^t(\mathcal V)\subset\Reg$ for $0\le t\le t_x$ and $\phi^{t_x}(\mathcal V)\subset
F((-\eps_0,\eps_0)\times N)$. Then $\phi^{t_x}$ is a $C^1$ diffeomorphism of $\mathcal V$
onto an open set, and we put
\[
 W_x=\bigl(\phi^{t_x}|_{\mathcal V}\bigr)^{-1}\bigl(M\cap\phi^{t_x}(\mathcal V)\bigr).
\]
This is an embedded $C^1$ submanifold of $\mathcal V$ of dimension $m+1$ containing $x$, and
$X$ is tangent to it because $D\phi^{t_x}X=X\circ\phi^{t_x}$: (i) holds. A point $p\in
W_x$ stays in $\Reg$ for $t\in[0,t_x]$ and then follows the orbit of a point of $M\subset
W^s_\Reg(\gamma)$: (ii) holds.

\emph{Proof of} (iii). Let $p\in\mathcal V$ with $\phi^t(p)\in\mathcal U$ for all $t\ge
t_x$. Write $\phi^{t_x}(p)=F(t,\sigma)$ with $|t|<\eps_0$, $\sigma\in N$. Let $\sigma_0=
\sigma$ and suppose $\sigma_k\in N$. Then $\sigma_{k+1}=T(\sigma_k)\in K$, and
$\sigma_{k+1}=\phi^{t_x+\vartheta}(p)$ with $\vartheta\ge\tau(\sigma)-t>\tau_0-2\eps_0>0$,
so $\sigma_{k+1}\in K\cap\mathcal U\subset N$. Thus $T^k(\sigma)\in N$ for all $k$, $\sigma\in
W^s_{\mathrm{loc}}$ by (a), $\phi^{t_x}(p)\in M$ and $p\in W_x$.

\emph{Proof of} (iv). We first show: for $\sigma\in W^s_{\mathrm{loc}}$ and $v\in
T_\sigma\Lambda$,
\begin{equation}\label{eq:ch-bounded}
 \sup_{t\ge0}|D\phi^t(\sigma)v|<\infty\iff v\in\R X(\sigma)\oplus T_\sigma
 W^s_{\mathrm{loc}} .
\end{equation}
Let $\sigma_k=T^k(\sigma)$, $t_0=0$, $t_{k+1}=t_k+\tau(\sigma_k)$. For $\sigma'\in Q$ and
$w'\in T_{\sigma'}\Sigma_0$ let $|w'|_\Psi=|D\Psi^{-1}w'|$. By compactness of $Q$ and of
$[0,\tau_0+\eps_0]\times Q$ there is $C\ge1$ such that for $\sigma'\in Q$, $w'\in
T_{\sigma'}\Sigma_0$, $c'\in\R$, $0\le t'\le\tau_0+\eps_0$:
\[
\begin{gathered}
 |w'|\le C|w'|_\Psi,\qquad |w'|_\Psi\le C|w'+c'X(\sigma')|,\qquad |X(\sigma')|\le C,\\
 |D\tau(\sigma')w'|\le C|w'|_\Psi,\qquad \|D\phi^{t'}(\sigma')\|\le C ;
\end{gathered}
\]
the second inequality holds because the projection of $T_{\sigma'}\Lambda$ onto
$T_{\sigma'}\Sigma_0$ along $X(\sigma')$ depends continuously on $\sigma'$. Write
$v=cX(\sigma)+w$ with $w\in T_\sigma\Sigma_0$ (by \ref{chD1}). Differentiating
$T(\sigma')=\phi^{\tau(\sigma')}(\sigma')$ gives $DT(\sigma')w'=D\phi^{\tau(\sigma')}
(\sigma')w'+(D\tau(\sigma')w')X(T\sigma')$, and with $D\phi^tX=X\circ\phi^t$ we get by
induction
\[
 D\phi^{t_k}(\sigma)v=DT^k(\sigma)w+c_kX(\sigma_k),\qquad c_0=c,\quad
 c_{k+1}=c_k-D\tau(\sigma_k)DT^k(\sigma)w .
\]
If $w\in T_\sigma W^s_{\mathrm{loc}}$, then by Lemma~\ref{lem:ch-box}(c) $DT^k(\sigma)w\in
T_{\sigma_k}W^s_{\mathrm{loc}}$ and $|DT^k(\sigma)w|_\Psi\le a^k|w|_\Psi$; hence $|c_k|\le
|c|+C|w|_\Psi/(1-a)$ and $|D\phi^{t_k}(\sigma)v|\le C|w|_\Psi+C|c_k|$ are bounded, and for
$t\in[t_k,t_{k+1}]$, $|D\phi^t(\sigma)v|=|D\phi^{t-t_k}(\sigma_k)D\phi^{t_k}(\sigma)v|$ is
bounded by $C$ times the same bound. If $w\notin T_\sigma W^s_{\mathrm{loc}}$, the\/
$\mathsf E^u$-component $w_u$ of $D\Psi^{-1}w$ is not $0$, and by Lemma~\ref{lem:ch-box}(c)
the\/ $\mathsf E^u$-component of $D\Psi^{-1}DT^k(\sigma)w$ is $U_u(\hat\sigma_{k-1})\cdots
U_u(\hat\sigma_0)w_u$, $\hat\sigma_i=\Psi^{-1}(\sigma_i)$, of norm $\ge b^k|w_u|$. Hence
$|D\phi^{t_k}(\sigma)v|\ge C^{-1}|DT^k(\sigma)w|_\Psi\ge C^{-1}b^k|w_u|\to\infty$. This
proves \eqref{eq:ch-bounded}. Since $D\phi^t(x)$ is bounded for $t\in[0,t_x]$ and
$D\phi^t(x)=D\phi^{t-t_x}(\sigma_x)D\phi^{t_x}(x)$ for $t\ge t_x$, \eqref{eq:ch-bounded}
gives $E^s_x=D\phi^{t_x}(x)^{-1}(\R X(\sigma_x)\oplus T_{\sigma_x}W^s_{\mathrm{loc}})=
D\phi^{t_x}(x)^{-1}(T_{\sigma_x}M)=T_xW_x$. In particular $\dim E^s_x=m+1$.

The statements for $W^u_\Reg(\gamma)$ follow by the same proof applied to $-X$ (see the
remark before the lemma).

(c) The whole orbit of $x$ has compact closure, so $|D\phi^t(x)X(x)|=|X(\phi^t(x))|$ is
bounded for $t\in\R$; thus $X(x)\in E^u_x\cap E^s_x$. Since $\dim E^u_x=\dim E^s_x=m+1$ and
$\dim T_x\Lambda=2m+1$, we have $\dim(E^u_x+E^s_x)=2m+2-\dim(E^u_x\cap E^s_x)$, which gives
the equivalence. Assume $E^u_x+E^s_x=T_x\Lambda$. As $W^s_x$ is an embedded submanifold,
there are an open $\mathcal V''\ni x$ and a $C^1$ submersion $g:\mathcal V''\to\R^m$ with
$W^s_x\cap\mathcal V''=g^{-1}(0)$; then $\ker Dg(x)=E^s_x$. Let $\iota$ be a $C^1$ embedding
of an open ball $D\subset\R^{m+1}$ onto an open subset of $W^u_x$ with $\iota(0)=x$ and
$\iota(D)\subset\mathcal V''$. The image of $D\iota(0)$ is $E^u_x$, and
$Dg(x)(E^u_x)=Dg(x)(E^u_x+E^s_x)=\R^m$; so $g\circ\iota$ is a submersion at $0$, and by the
implicit function theorem there is an open neighbourhood $D'\subset D$ of $0$ (a product of
a ball and an interval in suitable linear coordinates) such that
$Z=\{v\in D':g(\iota(v))=0\}$ is the graph of a $C^1$ map over the interval, hence a
connected embedded $C^1$ curve. Since $\iota(D')$ is open in $W^u_x$, there is an open set
$\mathcal V^*\subset\mathcal V''$ with $W^u_x\cap\mathcal V^*=\iota(D')$; then
$W^u_x\cap W^s_x\cap\mathcal V^*=\iota(Z)=:\mathcal A$, an embedded open arc through $x$.
By the construction in (b), $\phi^t(x)\in W^s_x$ for $|t|$ small, since
$\phi^{t_x+t}(x)=F(t,\sigma_x)\in M$ and
$\phi^t(x)\in\mathcal V$; in the same way $\phi^t(x)\in W^u_x$ for $|t|$ small. Hence for
small $\eps'>0$ the orbit arc $\mathcal O=\{\phi^t(x):|t|<\eps'\}$ lies in $W^u_x\cap W^s_x
\cap\mathcal V^*=\mathcal A$. A connected $1$-manifold contained in another $1$-manifold is
open in it (invariance of domain), so $\mathcal O=\mathcal A\cap\mathcal V_4$ for an open set
$\mathcal V_4$. With $\mathcal V'=\mathcal V^*\cap\mathcal V_4$ we get $W^u_x\cap W^s_x\cap
\mathcal V'=\mathcal A\cap\mathcal V_4=\mathcal O$.
\end{proof}

\begin{lemma}[the stable end]\label{lem:ch-phase}
Let $\gamma\subset\Reg$ be a hyperbolic cycle and $y\in W^s_\Reg(\gamma)$.
\begin{enumerate}[label=\textup{(\alph*)},leftmargin=*]
\item For every open set $A\supset\gamma$ there is $t_A$ with $\phi^t(y)\in W^s_A(\gamma)$
for all $t\ge t_A$.
\item For every $z\in\gamma$, every neighbourhood\/ $\mathcal V_z$ of $z$ and every
$T_1\in\R$ there is $t\ge T_1$ with $\phi^t(y)\in\mathcal V_z$.
\end{enumerate}
\end{lemma}

\begin{proof}
(a) By Section~\ref{ss:ch-setting} there is $t_A$ with $\phi^t(y)\in A$ for $t\ge t_A$. For
$t\ge t_A$ the point $\phi^t(y)$ lies in $A$, its forward orbit is defined and lies in $A$,
and its distance to $\gamma$ tends to $0$.

(b) We may assume $\mathcal V_z$ open. Let $\tau_0$ be the period of $\gamma$. For $p\in
\gamma$ choose $s_p\in[0,\tau_0)$ with $\phi^{s_p}(p)=z$; the set $P_p=\{q\in\mathcal
D_{s_p}:\phi^{s_p}(q)\in\mathcal V_z\}$ is open and contains $p$. Let $P$ be the union of
the $P_p$, $p\in\gamma$. By (a) with $A=P$ there is $t_P$ such that $\phi^t(y)$ is defined
and lies in $P$ for $t\ge t_P$. Let $t_1=\max(T_1,t_P)$; then $\phi^{t_1}(y)\in P$, say
$\phi^{t_1}(y)\in P_p$, and $\phi^{t_1+s_p}(y)\in\mathcal V_z$.
\end{proof}

\subsection{Transfer pairs and chains}\label{ss:ch-transfer}

\begin{proposition}[transfer through a link]\label{prop:ch-link}
Let $\gamma_1,\gamma_2$ be hyperbolic cycles in $\Reg$, equal or not, and suppose that
there is a link from $\gamma_1$ to $\gamma_2$ in $\Reg$. Then $(\gamma_1,\gamma_2)$ is a
transfer pair in $\Reg$. Moreover, for every $y\in W^s_\Reg(\gamma_1)$, every neighbourhood\/
$\mathcal V$ of $y$, every $t_*\ge0$ and every $\eta>0$ there is a point $p\in\mathcal V\cap
W^s_\Reg(\gamma_2)$ with $\dist(\phi^t(p),\phi^t(y))<\eta$ for $0\le t\le t_*$.
\end{proposition}

\input{figures/fig-transfer}

\begin{proof}
The second statement follows from the first applied to $\mathcal V\cap\mathcal V'$, where
$\mathcal V'$ is given by Lemma~\ref{lem:ch-arc} with $J=[0,t_*]$, $O=\Lambda$. We prove the
first. Let $x$ be the link, $y\in W^s_\Reg(\gamma_1)$ and $\mathcal V$ a neighbourhood of
$y$. Fix the data of Lemma~\ref{lem:ch-data} for $\gamma_1$ (with some $z_0$, $\Sigma_0$).
The four steps below are shown in Figure~\ref{fig:transfer}.

\emph{Step 1: a transverse disc near $y$.} By Lemma~\ref{lem:ch-local}(b) there is $t_y\ge0$
with $\sigma_y=\phi^{t_y}(y)\in W^s_{\mathrm{loc}}$, say $\sigma_y=\Psi(s_y,0)$, $|s_y|<r$.
By Lemma~\ref{lem:ch-arc} there is an open neighbourhood $\mathcal V_1\subset\mathcal V\cap
\mathcal D_{t_y}$ of $y$ with $\phi^t(\mathcal V_1)\subset\Reg$ for $0\le t\le t_y$; then
$O_1=\phi^{t_y}(\mathcal V_1)$ is an open neighbourhood of $\sigma_y$. Choose $\rho>0$ with
$\{s_y\}\times D^u_\rho\subset\mathring Q_r$ and $\Delta=\Psi(\{s_y\}\times D^u_\rho)\subset
O_1$. This is an embedded $C^1$ disc of dimension $m$ in $\Sigma_0$ through $\sigma_y$, and
$T_{\sigma_y}\Delta=D\Psi(\{0\}\times\mathsf E^u)$ is a complement of
$T_{\sigma_y}W^s_{\mathrm{loc}}=D\Psi(\mathsf E^s\times\{0\})$.

\emph{Step 2: the link.} By Lemma~\ref{lem:ch-local}(b) for $W^u_\Reg(\gamma_1)$ there is
$t^u\ge0$ with $w=\phi^{-t^u}(x)\in W^u_{\mathrm{loc}}$, say $w=\Psi(0,u_w)$, $|u_w|<r$, and
$E^u_x=D\phi^{t^u}(w)(\R X(w)\oplus T_wW^u_{\mathrm{loc}})$. Since $E^u_x+E^s_x=T_x\Lambda$
and $X(x)=D\phi^{t^u}(w)X(w)\in E^s_x$, the $m$-dimensional space
$D\phi^{t^u}(w)(T_wW^u_{\mathrm{loc}})$ and the $(m+1)$-dimensional space $E^s_x$ span
$T_x\Lambda$, so they are complementary. By Lemma~\ref{lem:ch-local}(b) for $\gamma_2$
there is a submanifold $W^{(2)}=W^s_x\subset W^s_\Reg(\gamma_2)$ of dimension $m+1$ through
$x$ with $T_xW^{(2)}=E^s_x$. The orbit arc from $w$ to $x$ lies in $\Reg$, because $x\in
W^u_\Reg(\gamma_1)$; by Lemma~\ref{lem:ch-arc} there is an open neighbourhood $O_w\subset
\mathcal D_{t^u}$ of $w$ with $\phi^t(O_w)\subset\Reg$ for $0\le t\le t^u$. Let
$O_\Phi=\{(s,u)\in\mathring Q_r:\Psi(s,u)\in O_w\}$ and $\Phi=\phi^{t^u}\circ\Psi$ on
$O_\Phi$. Then $\Phi(0,u_w)=x\in W^{(2)}$ and $D_u\Phi(0,u_w)(\mathsf E^u)=
D\phi^{t^u}(w)(T_wW^u_{\mathrm{loc}})$ is a complement of $T_xW^{(2)}$.

\emph{Step 3: inclination.} By Lemma~\ref{lem:ch-inclination} applied to $T$ on $\Sigma_0$
and the disc $\Delta$, for every $j\ge1$ there are $k_j$, $\Delta_j'\subset\Delta$ and a
$C^1$ map $h_j:D^u_r\to\mathsf E^s$ with $T^i(\Delta_j')\subset Q$ for $0\le i\le k_j$,
$T^{k_j}(\Delta_j')=\Psi(\operatorname{graph}h_j)$ and $\sup|h_j|+\sup\|Dh_j\|<1/j$. Choose
$\rho_w>0$ with $\{|u-u_w|\le\rho_w\}\subset D^u_r$ and $\{0\}\times\{|u-u_w|\le\rho_w\}
\subset O_\Phi$. By Lemma~\ref{lem:ch-persist} (with $M=\Lambda$, $n=2m+1$, $n_u=m$,
$W=W^{(2)}$ and the restrictions of $h_j$ to $\{|u-u_w|<\rho_w\}$), for some $j$ there is
$u_j$ with $(h_j(u_j),u_j)\in O_\Phi$ and $\Phi(h_j(u_j),u_j)\in W^{(2)}$.

\emph{Step 4: the orbit.} Let $q=\Psi(h_j(u_j),u_j)\in O_w\cap T^{k_j}(\Delta_j')$, let
$\sigma'=T^{-k_j}(q)\in\Delta_j'\subset O_1$ and $p=(\phi^{t_y}|_{\mathcal V_1})^{-1}
(\sigma')\in\mathcal V_1\subset\mathcal V$. The orbit of $p$ stays in $\Reg$ for $t\in[0,t_y]$
and reaches $\sigma'$; since $T^i(\sigma')\in Q\subset\Sigma_0'$ for $i<k_j$, by \ref{chD2} it
continues in $\Reg$ from $T^i(\sigma')$ to $T^{i+1}(\sigma')$ and reaches $q$; it continues
in $\Reg$ for the time $t^u$, because $q\in O_w$, and reaches $\phi^{t^u}(q)=\Phi(h_j(u_j),
u_j)\in W^{(2)}\subset W^s_\Reg(\gamma_2)$. Hence $p\in W^s_\Reg(\gamma_2)$.
\end{proof}

\begin{lemma}[composition of transfer pairs]\label{lem:ch-compose}
Let $\gamma,\gamma_1,\gamma_2,\gamma_3$ be hyperbolic cycles in $\Reg$.
\begin{enumerate}[label=\textup{(\alph*)},leftmargin=*]
\item $(\gamma,\gamma)$ is a transfer pair in $\Reg$.
\item If $(\gamma_1,\gamma_2)$ and $(\gamma_2,\gamma_3)$ are transfer pairs in $\Reg$, so is
$(\gamma_1,\gamma_3)$.
\item Let $A\subset\Reg'$ be open subsets of $\Lambda$, and let $\gamma_1,\gamma_2\subset A$
be hyperbolic cycles such that $(\gamma_1,\gamma_2)$ is a transfer pair in $A$. Then
$(\gamma_1,\gamma_2)$ is a transfer pair in $\Reg'$. In particular, if $\Reg\subset\Reg'$,
then every transfer pair in $\Reg$ is a transfer pair in $\Reg'$, and every chain in $\Reg$
is a chain in $\Reg'$.
\end{enumerate}
\end{lemma}

\begin{proof}
(a) If $y\in W^s_\Reg(\gamma)$, then $y\in\mathcal V\cap W^s_\Reg(\gamma)$ for every
neighbourhood $\mathcal V$ of $y$.

(b) Let $y\in W^s_\Reg(\gamma_1)$ and let $\mathcal V$ be a neighbourhood of $y$; it contains
an open neighbourhood $\mathcal V^\circ$ of $y$. There is $y'\in\mathcal V^\circ\cap
W^s_\Reg(\gamma_2)$. As $\mathcal V^\circ$ is a neighbourhood of $y'$, there is
$y''\in\mathcal V^\circ\cap W^s_\Reg(\gamma_3)\subset\mathcal V\cap W^s_\Reg(\gamma_3)$.

(c) Let $y\in W^s_{\Reg'}(\gamma_1)$ and let $\mathcal V$ be a neighbourhood of $y$. The
cycles are hyperbolic cycles in $\Reg'$. By Lemma~\ref{lem:ch-phase}(a) (in $\Reg'$) there
is $t_A\ge0$ with $y_A=\phi^{t_A}(y)\in W^s_A(\gamma_1)$. By Lemma~\ref{lem:ch-arc} there is
an open neighbourhood $\mathcal V_1\subset\mathcal V\cap\mathcal D_{t_A}$ of $y$ with
$\phi^t(\mathcal V_1)\subset\Reg'$ for $0\le t\le t_A$. The set $\phi^{t_A}(\mathcal V_1)$ is
an open neighbourhood of $y_A$, so it contains a point $q\in W^s_A(\gamma_2)$. The point
$p=\phi^{-t_A}(q)$ lies in $\mathcal V_1\subset\mathcal V$, its orbit stays in $\Reg'$ for
$t\in[0,t_A]$, and for $t\ge t_A$ it follows the forward orbit of $q$, which lies in
$A\subset\Reg'$ and tends to $\gamma_2$. Hence $p\in\mathcal V\cap W^s_{\Reg'}(\gamma_2)$.
The last sentence is the case $A=\Reg$.
\end{proof}

\begin{theorem}[one orbit]\label{thm:ch-orbit}
Let $\gamma_0,\dots,\gamma_N$ be a chain in $\Reg$, and let\/ $\mathcal V_0,\dots,
\mathcal V_N\subset\Lambda$ be open sets with $\mathcal V_i\cap\gamma_i\ne\varnothing$. Then
there are $x\in\mathcal V_0$ and times $0=t_0<t_1<\dots<t_N$ such that $\phi^t(x)\in\Reg$
for $0\le t\le t_N$ and $\phi^{t_i}(x)\in\mathcal V_i$ for all $i$.
\end{theorem}

\begin{proof}
For $0\le i\le N$ let $R_i$ be the set of the points $q\in\Lambda$ for which there are
$x\in\mathcal V_0$ and times $0=t_0<t_1<\dots<t_i<s$ such that $\phi^t(x)$ is defined and
lies in $\Reg$ for $0\le t\le s$, $\phi^{t_l}(x)\in\mathcal V_l$ for $0\le l\le i$, and
$\phi^s(x)=q$. We call $(x,t_0,\dots,t_i,s)$ \emph{data} for $q$.

\emph{$R_i$ is open.} Let $q\in R_i$ with data $(x,t_0,\dots,t_i,s)$. By
Lemma~\ref{lem:ch-arc}, applied to $q$ with $J=[-s,0]$, $O=\Reg$, and with $J=\{t_l-s\}$,
$O=\mathcal V_l$ for $0\le l\le i$, there is an open neighbourhood $\mathcal Q$ of $q$ such
that for $q'\in\mathcal Q$ the point $\phi^t(q')$ is defined and in $\Reg$ for $-s\le t\le
0$, and $\phi^{t_l-s}(q')\in\mathcal V_l$. Then $(\phi^{-s}(q'),t_0,\dots,t_i,s)$ is data for
$q'$, so $\mathcal Q\subset R_i$.

\emph{Induction.} We show $R_i\cap W^s_\Reg(\gamma_i)\ne\varnothing$ for $0\le i\le N$. For
$i=0$ take $z\in\mathcal V_0\cap\gamma_0$; then $(z,0,1)$ is data for $\phi^1(z)$, and
$\phi^1(z)\in\gamma_0\subset W^s_\Reg(\gamma_0)$. Let $1\le i\le N$ and $q\in R_{i-1}\cap
W^s_\Reg(\gamma_{i-1})$. Since $(\gamma_{i-1},\gamma_i)$ is a transfer pair in $\Reg$ and
$R_{i-1}$ is an open neighbourhood of $q$, there is $q'\in R_{i-1}\cap W^s_\Reg(\gamma_i)$;
let $(x,t_0,\dots,t_{i-1},s)$ be data for $q'$. Choose $z\in\mathcal V_i\cap\gamma_i$. By
Lemma~\ref{lem:ch-phase}(b) with $\mathcal V_z=\mathcal V_i$ and $T_1=1$ there is $t^*\ge1$
with $\phi^{t^*}(q')\in\mathcal V_i$. Put
$t_i=s+t^*$ and $s'=t_i+1$. The forward orbit of $q'$ is defined and lies in $\Reg$, so
$(x,t_0,\dots,t_i,s')$ is data for $q''=\phi^{t^*+1}(q')$; and $q''\in W^s_\Reg(\gamma_i)$,
because this set is forward invariant. Thus $q''\in R_i\cap W^s_\Reg(\gamma_i)$.

For $i=N$ we obtain a point of $R_N$; its data give $x$ and $t_0<\dots<t_N$ as required.
\end{proof}

\subsection{Long arcs of invariant curves of a twist map}\label{ss:ch-arcs}
Let $G$ be a $C^1$ diffeomorphism of $\R^2$ and $\xi$ a fixed point of $G$ such that $DG(\xi)$
has eigenvalues $\lambda,\mu$ with $|\lambda|<1<|\mu|$. Lemma~\ref{lem:ch-box} applies with
$n=2$, $n_s=n_u=1$; we fix its data and $r=r_1$, and put $N(\xi)=\Psi(\mathring Q_r)$,
$W^s_{\mathrm{loc}}(\xi)$, $W^u_{\mathrm{loc}}(\xi)$ as in Section~\ref{ss:ch-fixed}. Let
\[
 W^s(\xi;G)=\{z:G^k(z)\to\xi\ (k\to+\infty)\},\qquad
 W^u(\xi;G)=\{z:G^{-k}(z)\to\xi\ (k\to+\infty)\}.
\]
If $z\in W^u(\xi;G)$, then $G^{-k}(z)\in N(\xi)$ for all $k\ge l$ for some $l$, so
$G^{-l}(z)\in W^u_{\mathrm{loc}}(\xi)$ by Lemma~\ref{lem:ch-box}(a); conversely
$G^{-k}(w)\to\xi$ for $w\in W^u_{\mathrm{loc}}(\xi)$. Hence $W^u(\xi;G)=\bigcup_{l\ge0}
G^l(W^u_{\mathrm{loc}}(\xi))$, an increasing union (as $G^{-1}(W^u_{\mathrm{loc}}(\xi))
\subset W^u_{\mathrm{loc}}(\xi)$) of embedded $C^1$ open arcs containing $\xi$; in
particular $G(W^u(\xi;G))=W^u(\xi;G)$. For $z\in W^u(\xi;G)$ the \emph{tangent line} of
$W^u(\xi;G)$ at $z$ is the tangent line at $z$ of $G^l(W^u_{\mathrm{loc}}(\xi))$ for any $l$
with $z$ in this arc; it does not depend on $l$, because a $1$-dimensional embedded
submanifold contained in another one has the same tangent lines. The same applies to
$W^s(\xi;G)=\bigcup_lG^{-l}(W^s_{\mathrm{loc}}(\xi))$. Two such curves are \emph{transverse}
at a common point if their tangent lines there are different. If a $C^1$ immersion $\beta$
of an interval takes values in an embedded arc $G^l(W^u_{\mathrm{loc}}(\xi))$, then
$D\beta(u)$ spans the tangent line at $\beta(u)$ (use a submanifold chart).

\begin{lemma}[heteroclinic chains]\label{lem:ch-hetero}
Let $\xi_0,\dots,\xi_L$, $L\ge1$, be fixed points of $G$ as above, and suppose that for
$0\le i<L$ the curves $W^u(\xi_i;G)$ and $W^s(\xi_{i+1};G)$ are transverse at some point.
Then $W^u(\xi_0;G)$ and $W^s(\xi_L;G)$ are transverse at some point.
\end{lemma}

\begin{proof}
By induction it suffices to treat $L=2$. Let $c\in W^u(\xi_0)\cap W^s(\xi_1)$ and $e\in
W^u(\xi_1)\cap W^s(\xi_2)$ be points of transversality. We use the data of
Lemma~\ref{lem:ch-box} at $\xi_1$. As $G^k(c)\to\xi_1$, there is $k_c$ with $G^k(c)\in
N(\xi_1)$ for $k\ge k_c$, so $c'=G^{k_c}(c)\in W^s_{\mathrm{loc}}(\xi_1)$. Let $l$ be such
that $c$ lies in the embedded arc $G^l(W^u_{\mathrm{loc}}(\xi_0))$, let $A_c$ be an open
subarc of it containing $c$, and $\Delta=G^{k_c}(A_c)$. Then $\Delta$ is an embedded $C^1$
arc through $c'$, contained in $G^{l+k_c}(W^u_{\mathrm{loc}}(\xi_0))$, and transverse at $c'$
to $W^s_{\mathrm{loc}}(\xi_1)$, because $DG^{k_c}(c)$ maps the two different tangent lines at
$c$ to the tangent lines at $c'$.

Similarly there is $l_e$ with $w=G^{-l_e}(e)\in W^u_{\mathrm{loc}}(\xi_1)$, $w=\Psi(0,u_w)$,
and $k'$ with $G^{k'}(e)\in W^s_{\mathrm{loc}}(\xi_2)$; put $W=G^{-k'}(W^s_{\mathrm{loc}}
(\xi_2))$, an embedded $C^1$ arc through $e$. Let $\Phi=G^{l_e}\circ\Psi$ on $\mathring
Q_r$. Then $\Phi(0,u_w)=e$, and $D_u\Phi(0,u_w)(\mathsf E^u)$ is the tangent line of
$W^u(\xi_1)$ at $e$, which is different from that of $W$. By
Lemma~\ref{lem:ch-inclination} there are, for every $j$, $k_j$, $\Delta_j'\subset\Delta$
and $h_j:D^u_r\to\mathsf E^s$ with $G^{k_j}(\Delta_j')=\Psi(\operatorname{graph}h_j)$ and
$\sup|h_j|+\sup\|Dh_j\|<1/j$. By Lemma~\ref{lem:ch-persist} (with $M=\R^2$, $n_u=1$) for some
$j$ there is $u_j$ near $u_w$ such that $\beta(u)=\Phi(h_j(u),u)$ satisfies $\beta(u_j)\in W$
and $D\beta(u_j)$ spans a line different from the tangent line of $W$ at $\beta(u_j)$. Now
$\beta$ takes values in $G^{l_e+k_j}(\Delta)\subset G^{L'}(W^u_{\mathrm{loc}}(\xi_0))$,
$L'=l+k_c+k_j+l_e$, so $D\beta(u_j)$ spans the tangent line of $W^u(\xi_0)$ at
$\beta(u_j)$, and $W\subset W^s(\xi_2)$. Thus $W^u(\xi_0)$ and $W^s(\xi_2)$ are transverse at
$\beta(u_j)$.
\end{proof}

Now let $F$ be the lift to $\R^2$ of an area and orientation preserving $C^1$
diffeomorphism $f$ of the cylinder $\T\times\R$ with the twist property
$\partial x'/\partial p>0$, where $F(x,p)=(x',p')$ and $F(x+1,p)=F(x,p)+(1,0)$, as in
Section~\ref{sec:twist}. Let $h_-<h_+$ be continuous $1$-periodic functions whose graphs are
$F$-invariant, i.e. $F(\operatorname{graph}h_\pm)=\operatorname{graph}h_\pm$. (The inclusion
$F(\operatorname{graph}h_\pm)\subset\operatorname{graph}h_\pm$ implies equality: the image is
a connected subset of the graph, which is a line, and it is invariant under the translation
by $(1,0)$, so it is unbounded in both directions.) Put
\[
 \mathcal S=\{(x,p)\in\R^2:h_-(x)<p<h_+(x)\} .
\]

\begin{proposition}[long arcs]\label{prop:ch-arcs}
Let $\mathfrak o$ be a hyperbolic periodic orbit of $f$ of type $(m,q)$, i.e.
$F^q(\zeta)=\zeta+(m,0)$ for its lifted points $\zeta$ \textup{(}in this proposition $m$ is
an integer, not the half-dimension of\/ $\Lambda$\textup{)}, lying strictly between the
graphs, and let $G=F^q-(m,0)$. The lifted points of\/ $\mathfrak o$ are fixed points of $G$;
enumerate them as $\zeta_j$, $j\in\Z$, so that their first coordinates are nondecreasing in
$j$ \textup{(}if the first coordinates are pairwise distinct, this is the ordering
$\dots<\zeta_j<\zeta_{j+1}<\dots$\textup{)}. Assume that for every $j$ there are a point of
$W^u(\zeta_j;G)\cap W^s(\zeta_{j+1};G)$ and a point of $W^u(\zeta_{j+1};G)\cap
W^s(\zeta_j;G)$ at which the two curves are transverse \textup{(}Figure~\ref{fig:long-arcs}\textup{)}. Then for every $R>0$ and every $j$
there is a compact arc of $W^u(\zeta_j;G)$ which starts at $\zeta_j$, lies in\/ $\mathcal S$,
and ends at a point whose first coordinate exceeds that of $\zeta_j$ by more than $R$; and
there is one which ends at a point whose first coordinate is smaller than that of $\zeta_j$
by more than $R$. The same holds for $W^s(\zeta_j;G)$.
\end{proposition}

\input{figures/fig-long-arcs}

\begin{proof}
\emph{Fixed points.} Let $\zeta$ be a lifted point and $\zeta'=F^i(\zeta)+(l,0)$ another one.
Since $F$ commutes with the translation by $(1,0)$, $G(\zeta')=F^i(F^q(\zeta))+(l-m,0)=
F^i(\zeta)+(l,0)=\zeta'$. As $f$ preserves area and orientation, $\det DF=1$, so $\det
DG(\zeta_j)=1$; since $DG(\zeta_j)=DF^q(\zeta_j)$ has no eigenvalue on the unit circle, its
eigenvalues are real, $\lambda$ and $1/\lambda$ with $0<|\lambda|<1$. So the preceding
definitions and Lemma~\ref{lem:ch-hetero} apply to every $\zeta_j$. Every strip
$[a,a+1)\times\R$ contains exactly as many lifted points as $\mathfrak o$ has points, so such
an enumeration exists, and the first coordinate $x(\zeta_j)$ tends to $\pm\infty$ as
$j\to\pm\infty$.

\emph{Invariance of $\mathcal S$.} The complement of $\operatorname{graph}h_+$ is the
disjoint union of the open connected sets $\{p>h_+(x)\}$ and $\{p<h_+(x)\}$ (each is
homeomorphic to a half-plane by $(x,p)\mapsto(x,p-h_+(x))$). The homeomorphism $F$ maps this
complement onto itself, hence maps $\{p<h_+(x)\}$ into one of the two sets; since it maps
$\operatorname{graph}h_-\subset\{p<h_+(x)\}$ onto itself, $F(\{p<h_+(x)\})\subset\{p<h_+(x)\}$,
and the same for $F^{-1}$. In the same way $F$ maps $\{p>h_-(x)\}$ onto itself. Hence
$F(\mathcal S)=\mathcal S$. As $\mathcal S$ is invariant under integer translations,
$G(\mathcal S)=\mathcal S$. If $z\in W^u(\zeta_j;G)$, then $G^{-k}(z)\to\zeta_j\in\mathcal S$,
so $G^{-k}(z)\in\mathcal S$ for some $k$ ($\mathcal S$ is open), and $z\in\mathcal S$. Thus
$W^u(\zeta_j;G)\subset\mathcal S$, and likewise $W^s(\zeta_j;G)\subset\mathcal S$.

\emph{Far points.} Let $R>0$ and $j\in\Z$. Choose $J>j$ with $x(\zeta_J)>x(\zeta_j)+R+1$.
By Lemma~\ref{lem:ch-hetero} applied to $\xi_i=\zeta_{j+i}$, $0\le i\le J-j$, there is $c\in
W^u(\zeta_j;G)\cap W^s(\zeta_J;G)$. Since $G^k(c)\to\zeta_J$ and $W^u(\zeta_j;G)$ is
$G$-invariant, there is $k$ such that $z=G^k(c)\in W^u(\zeta_j;G)$ satisfies
$|z-\zeta_J|<1$; then $x(z)>x(\zeta_j)+R$. Now $z\in G^l(W^u_{\mathrm{loc}}(\zeta_j))$ for
some $l$, i.e. $z=G^l(\Psi(0,u_z))$ with the data $\Psi$ at $\zeta_j$ and $|u_z|<r$. The set
$G^l(\Psi(\{(0,\theta u_z):0\le\theta\le1\}))$ is a compact arc in $W^u(\zeta_j;G)\subset
\mathcal S$ from $G^l(\zeta_j)=\zeta_j$ to $z$. For the arc to the left apply
Lemma~\ref{lem:ch-hetero} to $\xi_i=\zeta_{j-i}$, using the transverse points of
$W^u(\zeta_{j-i};G)\cap W^s(\zeta_{j-i-1};G)$, and choose $J<j$ with
$x(\zeta_J)<x(\zeta_j)-R-1$.

\emph{Stable curves.} The proof for $W^u$ used only that $G$ is a $C^1$ diffeomorphism of
$\R^2$ with $G(\mathcal S)=\mathcal S$, that the $\zeta_j$ are fixed points of $G$ of the
type considered above with $x(\zeta_j)\to\pm\infty$ as $j\to\pm\infty$, and the two
families of transverse points. Since $W^s(\zeta;G)=W^u(\zeta;G^{-1})$ and
$W^u(\zeta;G)=W^s(\zeta;G^{-1})$, the map $G^{-1}$ has the same properties, the two families
being exchanged. Applying the result for $W^u$ to $G^{-1}$ gives the statement for $W^s$.
\end{proof}

The twist property of $f$ is not used in the proof; the preservation of area and orientation
is used only through $\det DG=1$.

\section{Return words and coincidence arcs}\label{sec:words}

This section is topological-dynamical and does not depend on the rest of the paper. On an
invariant Lipschitz graph $\Gamma$ with irrational rotation number of an area-preserving map
$f$ of the annulus we consider local area-preserving maps $S$, the \emph{branches}, and the
compositions of $S^{\pm1}$ and of powers of $f$, the \emph{words}. In the applications a
branch sends one label of a meeting to the other label of the same meeting. Under two
exclusion hypotheses \ref{K1}, \ref{K2} on words we prove that a word has no fixed point on
the minimal set of $\Gamma$ (Proposition~\ref{prop:wd-fixed}), that an arc of $\Gamma$ which a
branch maps into $\Gamma$ avoids the minimal set (Proposition~\ref{prop:wd-arc}), and a
variant for two annuli (Proposition~\ref{prop:wd-two}). Under the hypotheses
\ref{M2}--\ref{M4} on the singular set of a meeting surface we then show that a compact
connected set of meetings whose two labels lie on $\Gamma$ has each label in the closure of
one gap of the minimal set (Theorem~\ref{thm:wd-compact}).

\subsection{The invariant graph and its minimal set}\label{ss:wd-graph}

Let $\mathbb A=\T\times\R$ with the coordinates $(a,p)$, the area form $\omega=dp\wedge da$
and the flat metric. We use the covering $\R^2\to\mathbb A$, $(a,p)\mapsto(a\bmod1,p)$; a map
between open subsets of $\mathbb A$ is \emph{of class $C^1$} if its local lifts are, and a
$C^1$ map $F$ satisfies $F^*\omega=\omega$ if and only if the Jacobian determinant of every
local lift of $F$ equals $1$. Derivatives $DF(x)$ are written in the coordinates $(a,p)$.

Let $f:\mathcal D_f\to\mathcal D_f'$ be a $C^1$ diffeomorphism between open subsets of
$\mathbb A$ with $f^*\omega=\omega$. Let $\chi:\T\to\R$ be Lipschitz with constant $L$, let
$\Gamma=\{(a,\chi(a)):a\in\T\}\subset\mathcal D_f$ and $f(\Gamma)=\Gamma$. The projection
$p_\Gamma:\Gamma\to\T$, $(a,\chi(a))\mapsto a$, is a homeomorphism, and since $\Gamma$ is compact
and $f$ is injective, $f|_\Gamma$ is a homeomorphism of $\Gamma$. We assume that the circle
homeomorphism $\varphi=p_\Gamma\circ f\circ p_\Gamma^{-1}$ preserves the orientation and has an
irrational rotation number $\rot$; we fix a lift $\Phi:\R\to\R$ of $\varphi$ (an increasing
homeomorphism with $\Phi(b+1)=\Phi(b)+1$) and let $\rot=\lim_{n\to\infty}(\Phi^n(b)-b)/n$ be
its rotation number.

We regard $\chi$ also as a $1$-periodic function on $\R$ and put $\iota(b)=(b\bmod1,\chi(b))$,
$b\in\R$; then $\iota:\R\to\Gamma$ is a covering map and $f(\iota(b))=\iota(\Phi(b))$. An
\emph{open arc} of\/ $\Gamma$ is a set $\iota((b_0,b_1))$ with $0<b_1-b_0\le1$, a \emph{closed
arc} is a set $\iota([b_0,b_1])$ with $0<b_1-b_0<1$; in both cases $b_1-b_0$ is the
\emph{length} of the arc, its points are ordered by the parameter $b$, and $\iota(b_0)$,
$\iota(b_1)$ are its end points. Lengths of disjoint arcs add up to at most $1$. A map $F$ of
an arc into $\Gamma$ is \emph{increasing} (preserves the orientation) or \emph{decreasing} if
a continuous lift $\tilde F$, defined by $F(\iota(b))=\iota(\tilde F(b))$, is. For
$x=\iota(b)$ and $0<\eps<1$ the open arcs $\iota((b,b+\eps))$ and $\iota((b-\eps,b))$ are the
\emph{right} and \emph{left half-arcs} at $x$; a set $Y\subset\Gamma$ \emph{accumulates at
$x$ from the right} if it meets every right half-arc at $x$.

\begin{lemma}[maps of arcs]\label{lem:wd-arcs}
Let $J$ be an open arc of\/ $\Gamma$ and $F:J\to\Gamma$ a continuous injective map. Then
$F(J)$ is an open arc, $F$ is a homeomorphism of $J$ onto $F(J)$, and $F$ is either increasing
or decreasing. A compact connected subset of\/ $\Gamma$ with more than one point is either
$\Gamma$ or a closed arc.
\end{lemma}

\begin{proof}
Let $J=\iota((b_0,b_1))$ and let $\tilde F:(b_0,b_1)\to\R$ be a continuous lift. If
$\tilde F(b)=\tilde F(b')+m$ with $m\in\Z$, then $F(\iota(b))=F(\iota(b'))$, hence $b=b'$
and $m=0$ (note that $\iota$ is injective on $(b_0,b_1)$). Thus $\tilde F$ is continuous and
injective, hence strictly monotone; its image is an open interval of length at most $1$, on
which $\iota$ is injective and open. So $F=\iota\circ\tilde F\circ(\iota|_{(b_0,b_1)})^{-1}$
is a homeomorphism onto the open arc $F(J)$. For the last assertion let $Y\neq\Gamma$ be
compact and connected with more than one point, and $\iota(r)\notin Y$. Then
$\iota^{-1}(Y)\cap(r,r+1)$ is compact, connected (it is homeomorphic to $Y$ by $\iota$) and
has more than one point, hence is an interval $[b_0,b_1]$ with $0<b_1-b_0<1$.
\end{proof}

The next lemma collects what is used from Poincar\'e's theory of circle homeomorphisms. We
quote one theorem: \emph{there is a continuous nondecreasing map $H:\R\to\R$ with
$H(b+1)=H(b)+1$ and $H\circ\Phi=H+\rot$} \cite[Theorem~11.2.7 and its proof]{KH95}. We put
$h(\iota(b))=H(b)\bmod1$; this defines a continuous map $h:\Gamma\to\T$ of degree one with
$h\circ f=h+\rot$.

\begin{lemma}[the minimal set]\label{lem:wd-minimal}
\begin{enumerate}[label=\textup{(\alph*)},leftmargin=*]
\item For every $t\in\T$ the fibre $h^{-1}(t)$ is a point or a closed arc, and
 $f(h^{-1}(t))=h^{-1}(t+\rot)$. The set $N$ of the $t$ for which $h^{-1}(t)$ is a closed arc
 is countable.
\item The set $\cM=\Gamma\setminus\bigcup_{t\in N}\Int h^{-1}(t)$ \textup{(}interiors
 relative to $\Gamma$\textup{)} is the unique minimal set of $f|_\Gamma$. For every
 $x\in\Gamma$, every $y\in\cM$ and every open arc $V\ni y$ there are infinitely many $n>0$
 and infinitely many $n<0$ with $f^n(x)\in V$. In particular the orbit of every point of\/
 $\cM$ is dense in $\cM$ and returns to every relative neighbourhood of every point of\/ $\cM$
 at arbitrarily large positive and negative times.
\item $\cM$ is perfect.
\item The gaps \textup{(}components of\/ $\Gamma\setminus\cM$\textup{)} are the open arcs
 $\Int h^{-1}(t)$, $t\in N$. There are countably many of them; their closures are pairwise
 disjoint closed arcs; the closure $\bar G$ of a gap $G$ meets $\cM$ exactly in the two end
 points of\/ $\bar G$. The map $h$ is constant on the closure of each gap and injective on the
 complement of the union of the closures of the gaps; a fibre which is a point is a point
 of\/ $\cM$.
\item If $G$ is a gap, the sets $f^n(\bar G)$, $n\in\Z$, are pairwise disjoint closures of
 gaps, and their lengths tend to zero as $|n|\to\infty$.
\item Every point of\/ $\cM$ is accumulated by $\cM$ from the right or from the left. A point
 of\/ $\cM$ which is not an end point of a gap is accumulated by $\cM$ from both sides.
\end{enumerate}
Moreover, for every $N_0\ge1$ the sets $\{n\rot\bmod1:n\ge N_0\}$ and
$\{n\rot\bmod1:n\le-N_0\}$ are dense in $\T$; in particular $\Z+\rot\Z$ is dense in $\R$.
\end{lemma}

\begin{proof}
We begin with the last assertion. Let $0<\eps<1$. Among the $m+1$ points $n\rot\bmod1$,
$0\le n\le m$, where $m>1/\eps$, two lie in the same arc $[i/m,(i+1)/m)$; so there is $q\ge1$
with $q\rot=k+\theta$, $k\in\Z$, $0<|\theta|<\eps$ (here $\theta\ne0$ since $\rot$ is
irrational). The points $(N_0+iq)\rot\equiv N_0\rot+i\theta$, $i=0,1,\dots,\lceil1/|\theta|
\rceil$, go around $\T$ with steps of length $|\theta|<\eps$, so every arc of length $\eps$
contains one of them. The same holds for the points $(-N_0-iq)\rot$.

(a) Let $\tilde t$ be a lift of $t$. Since $H$ is continuous and $H(b+n)=H(b)+n$, the set
$H^{-1}(\tilde t)$ is nonempty and closed, and it is an interval because $H$ is
nondecreasing; it contains no interval $[b,b+1]$, since $H(b+1)\ne H(b)$. So
$H^{-1}(\tilde t)=[c,d]$ with $0\le d-c<1$, and $h^{-1}(t)=\iota(H^{-1}(\tilde t+\Z))=
\iota([c,d])$. From $h\circ f=h+\rot$ and the bijectivity of $f|_\Gamma$ we get
$f(h^{-1}(t))=h^{-1}(t+\rot)$. For distinct $t\in N$ the open arcs $\Int h^{-1}(t)$ are
disjoint and each of them contains a point $\iota(b)$ with $b\in\Q$; hence $N$ is countable.

(b) The set $\cM$ is closed, hence compact. By (a), $f$ maps $\Int h^{-1}(t)$ onto
$\Int h^{-1}(t+\rot)$ and $N+\rot=N$; therefore $f(\cM)=\cM$. If $t\in N$ and
$h^{-1}(t)=\iota([c,d])$, the point $\iota(c)$ lies in no other fibre and is not in
$\Int h^{-1}(t)$, so $\iota(c)\in\cM$; if $N=\varnothing$, then $\cM=\Gamma$. Thus
$\cM\ne\varnothing$.

Let $y\in\cM$ and let $V\ni y$ be an open arc; shrinking $V$ we may assume
$V=\iota((b,b'))$ with $b'-b<1$. If $H(b)=H(b')$, then $H$ is constant on $[b,b']$, the fibre
of $h(y)$ contains $V$, and $y$ lies in the interior of this fibre, which is impossible for
$y\in\cM$. So $H(b)<H(b')$. Let $J\subset\T$ be the image of the interval $(H(b),H(b'))$. If
$H(b'')\in(H(b),H(b'))+\Z$, choose the representative of $b''$ modulo $1$ in $(b,b+1]$; then
$H(b'')\in[H(b),H(b)+1]$, and since $H(b')\le H(b+1)=H(b)+1$, the only points of
$(H(b),H(b'))+\Z$ in this interval are those of $(H(b),H(b'))$. Hence $H(b'')<H(b')$, so
$b<b''<b'$; that is, $h^{-1}(J)\subset V$.
Now let $x\in\Gamma$. Since $h(f^n(x))=h(x)+n\rot$, the first paragraph gives infinitely many
$n>0$ and infinitely many $n<0$ with $h(f^n(x))\in J$, that is, $f^n(x)\in V$.

Consequently every nonempty closed $f$-invariant set $Z\subset\Gamma$ contains $\cM$: if
$x\in Z$ and $y\in\cM$, every open arc around $y$ contains a point $f^n(x)\in Z$. Hence $\cM$
is minimal, and every minimal set, containing $\cM$, equals $\cM$. If $x\in\cM$, then
$f^n(x)\in\cM$ for all $n$, which gives the last statement of (b).

(c) Let $y\in\cM$ and let $V\ni y$ be an open arc. By (b) there is $n\ne0$ with
$f^n(y)\in V\cap\cM$, and $f^n(y)\ne y$ because $h(f^n(y))=h(y)+n\rot\ne h(y)$.

(d) Let $t\in N$, $h^{-1}(t)=\iota([c,d])$. We saw that $\iota(c)\in\cM$, and similarly
$\iota(d)\in\cM$; these points are distinct since $d-c<1$. A connected subset of
$\Gamma\setminus\cM$ which meets $\iota((c,d))$ lies in $\Gamma\setminus\{\iota(c),\iota(d)\}$
and therefore in $\iota((c,d))$. So $\iota((c,d))$ is a component of $\Gamma\setminus\cM$, and
since $\Gamma\setminus\cM$ is the union of these open arcs, there are no other components.
The closures of the gaps are the fibres $h^{-1}(t)$, $t\in N$; they are pairwise disjoint, and
$\bar G\cap\cM$ consists of the two end points. If $x\ne y$ and $h(x)=h(y)$, the fibre through
$x$ and $y$ is not a point, so $x,y$ lie in the closure of a gap. A fibre $\{x\}$ is not the
closure of a gap, so $x$ lies in no gap, i.e.\ $x\in\cM$.

(e) If $G=\Int h^{-1}(t)$, then $f^n(\bar G)=h^{-1}(t+n\rot)$ by (a); these fibres are
distinct for distinct $n$ because $\rot$ is irrational, hence disjoint. The sum of their
lengths is at most $1$, so the lengths tend to zero.

(f) Let $y=\iota(b)\in\cM$. If a right half-arc $\iota((b,b+\eps))$ does not meet $\cM$, it
is contained in a gap $G$, and $y\in\bar G\cap\cM$ is an end point of $G$. If both a right and
a left half-arc at $y$ missed $\cM$, the point $y$ would be isolated in $\cM$, contrary
to~(c).
\end{proof}

\subsection{Branches and words}\label{ss:wd-words}

A \emph{branch} is a $C^1$ diffeomorphism $S:\mathcal D_S\to\mathcal D_S'$ between open
subsets of $\mathbb A$ with $S^*\omega=\omega$. Fix one branch $S$. The \emph{letters} are
$S$, $S^{-1}$ and $f^j$, $j\in\Z\setminus\{0\}$. A \emph{word} is a finite sequence of letters
$\mathsf w=g_k\cdots g_1$ (read from the right); the empty word is allowed. The
\emph{inverse} word is $\mathsf w^{-1}=g_1^{-1}\cdots g_k^{-1}$, where $(S^{\pm1})^{-1}=
S^{\mp1}$ and $(f^j)^{-1}=f^{-j}$; products and powers of words are defined by concatenation.
A word is \emph{reduced} if no two adjacent letters are $S,S^{-1}$ in either order and no two
adjacent letters are powers of $f$. A \emph{reduction step} cancels a pair $SS^{-1}$ or
$S^{-1}S$, or replaces two adjacent letters $f^if^j$ by $f^{i+j}$, deleting it if $i+j=0$.
A reduced form of $\mathsf w$ is a reduced word obtained from $\mathsf w$ by reduction steps;
it is unique by Lemma~\ref{lem:wd-group} below. A word is \emph{nontrivial} if its reduced
form is not empty.

The letter $f^j$, $j\ge1$, is \emph{admissible at $y$} if $y,f(y),\dots,f^{j-1}(y)$ are
defined and lie in $\mathcal D_f$; the letter $f^{j}$, $j\le-1$, is admissible at $y$ if
$y,f^{-1}(y),\dots,f^{j+1}(y)$ are defined and lie in $\mathcal D_f'$. The letters $S$ and
$S^{-1}$ are admissible on $\mathcal D_S$ and on $\mathcal D_S'$. The word
$\mathsf w=g_k\cdots g_1$ is \emph{admissible at $x$} if $g_1$ is admissible at $x_0=x$ and,
inductively, $g_i$ is admissible at $x_{i-1}=g_{i-1}(x_{i-2})$; the points $x_i$ are the
\emph{intermediate points} and $\mathsf w(x)=x_k$. Let $\operatorname{adm}(\mathsf w)$ denote
the set of the points at which $\mathsf w$ is admissible.

\begin{lemma}[admissibility]\label{lem:wd-adm}
Let $\mathsf w$, $\mathsf w_1$, $\mathsf w_2$ be words.
\begin{enumerate}[label=\textup{(\alph*)},leftmargin=*]
\item $\operatorname{adm}(\mathsf w)$ is open and $\mathsf w$ is a $C^1$ diffeomorphism of
 $\operatorname{adm}(\mathsf w)$ onto an open set, with $\mathsf w^*\omega=\omega$.
\item $\operatorname{adm}(\mathsf w_2\mathsf w_1)=\operatorname{adm}(\mathsf w_1)\cap
 \mathsf w_1^{-1}(\operatorname{adm}(\mathsf w_2))$ and $(\mathsf w_2\mathsf w_1)(x)=
 \mathsf w_2(\mathsf w_1(x))$.
\item $\operatorname{adm}(\mathsf w^{-1})=\mathsf w(\operatorname{adm}(\mathsf w))$, and the
 map $\mathsf w^{-1}$ is the inverse of the map $\mathsf w$.
\item Every letter $f^j$ is admissible at every point of\/ $\Gamma$, and $f^j(\Gamma)=\Gamma$.
\end{enumerate}
\end{lemma}

\begin{proof}
For one letter, (a) and (c) hold: $S^{\pm1}$ are diffeomorphisms between the open sets
$\mathcal D_S$, $\mathcal D_S'$; the letter $f^j$ is the composition of $|j|$ maps $f^{\pm1}$,
each a diffeomorphism between open sets, and its admissible set is the domain of this
composition; a point $z=f^j(y)$ ($j\ge1$) has the intermediate points
$f^{-1}(z)=f^{j-1}(y),\dots$, which lie in $\mathcal D_f'$ exactly when $f^{j-1}(y),\dots,y$
lie in $\mathcal D_f$ (similarly for $j\le-1$). Assertion (b) is the definition, and (a), (c)
follow from it by induction on the length, because a composition of diffeomorphisms between
open sets, restricted to the preimage of an open set, is a diffeomorphism between open sets.
Area preservation is preserved by composition. For (d), $\Gamma\subset\mathcal D_f$ and
$f(\Gamma)=\Gamma\subset\mathcal D_f'$.
\end{proof}

\begin{lemma}[words and the free product]\label{lem:wd-group}
Let $G$ be the free product of the infinite cyclic groups generated by $s$ and $t$, and let
$[\mathsf w]\in G$ be obtained from $\mathsf w$ by replacing $S^{\pm1}$ by $s^{\pm1}$ and
$f^j$ by $t^j$. Then every word has exactly one reduced form, two words have the same reduced
form if and only if they have the same image in $G$, and $\mathsf w$ is nontrivial if and only
if $[\mathsf w]\ne1$. In particular a nonempty reduced word is nontrivial, and if $\mathsf w$
is nontrivial then so are $\mathsf w^{-1}$, $\mathsf w^k$ \textup{(}$k\ge1$\textup{)} and
$f^j\mathsf wf^{-j}$ \textup{(}$j\in\Z$\textup{)}.
\end{lemma}

\begin{proof}
A reduction step does not change the image in $G$ and shortens the word, so every word is
transformed by finitely many steps into a reduced word with the same image. In a reduced word
the maximal blocks of consecutive letters $S^{\pm1}$ consist of equal letters, and two such
blocks are separated by exactly one letter $f^j$, $j\ne0$. Hence the image of a reduced word
is a product of syllables $s^m$, $t^j$ ($m,j\ne0$) which alternate between the two factors,
and the word is recovered from this product. By the normal form theorem for free products
\cite[Chapter~IV, Theorem~1.2]{LS77}, distinct alternating products are distinct elements of
$G$, and a nonempty one is not $1$. This proves the first three assertions. Further
$[\mathsf w^{-1}]=[\mathsf w]^{-1}$, $[\mathsf w^k]=[\mathsf w]^k$ and
$[f^j\mathsf wf^{-j}]=t^j[\mathsf w]t^{-j}$. In a free product every element of finite order is
conjugate to an element of finite order of a factor \cite[Chapter~IV, \S1]{LS77};
the factors are torsion free, hence so is $G$, and $[\mathsf w]^k\ne1$ if $[\mathsf w]\ne1$.
\end{proof}

The exclusion hypotheses for the given $f$ and $S$ are the following.
\begin{enumerate}[label=\textup{(K\arabic*)},leftmargin=*]
\item\label{K1} If a nontrivial word $\mathsf w$ is admissible at $x$ and $\mathsf w(x)=x$,
 then no eigenvalue of $D\mathsf w(x)$ is a root of unity.
\item\label{K2} There are no nontrivial words $\mathsf w$, $\mathsf u$ and points $x\ne x'$
 such that: $\mathsf w$ is admissible at $x$, $\mathsf w(x)=x$, and $x$ is a hyperbolic fixed
 point of\/ $\mathsf w$; $\mathsf u$ is admissible at $x'$ and $\mathsf u(x')=x'$; all the
 powers $\mathsf w^k$, $k\ge1$, are admissible at $x'$, and $\mathsf w^k(x')\to x$ as
 $k\to\infty$.
\end{enumerate}
The letters of the branch $S^{-1}$ are those of $S$; hence \ref{K1}, \ref{K2} for $S$ and for
$S^{-1}$ are the same hypotheses.

\smallskip\noindent\textbf{Two rings.} Let $(\mathbb A_i,f_i,\Gamma_i)$, $i=1,2$, be as above,
with the area forms $\omega_i$, rotation numbers $\rot_i$, minimal sets $\cM_i$ and maps
$h_i$, and let $S:\mathcal D_S\to\mathcal D_S'$ be a $C^1$ diffeomorphism from an open subset
of $\mathbb A_1$ onto an open subset of $\mathbb A_2$ with $S^*\omega_2=J\omega_1$, where
$J\ne0$ is a constant. The letters are $S$ (from ring $1$ to ring $2$), $S^{-1}$, $f_1^j$ and
$f_2^j$ ($j\ne0$). A word is \emph{composable} if each letter acts on the ring on which the
previous letter ends ($S$ and $f_1^j$ act on ring $1$, $S^{-1}$ and $f_2^j$ on ring $2$), and
\emph{closed} if it is composable and starts and ends on the same ring (the empty word is
closed on each ring). Reduction steps, reduced forms, nontriviality and admissibility are
defined as before, with $f$ replaced by $f_1$ or $f_2$; a reduction step transforms a
composable (closed) word into a composable (closed) word. Lemma~\ref{lem:wd-adm} holds
verbatim, except that $\mathsf w^*\omega_2=J^{\pm1}\omega_1$ for words from one ring to the
other. Hypotheses \ref{K1}, \ref{K2} are imposed on closed words.

\begin{lemma}[closed words of two rings]\label{lem:wd-closed-group}
Let $G_3$ be the free product of the infinite cyclic groups generated by $s,t_1,t_2$, with
$[\mathsf w]$ defined by $S^{\pm1}\mapsto s^{\pm1}$, $f_i^j\mapsto t_i^j$. For composable words
the assertions of Lemma~\ref{lem:wd-group} hold, with $f^j\mathsf wf^{-j}$ replaced by
$f_i^j\mathsf wf_i^{-j}$ for a word $\mathsf w$ closed on ring $i$. If a closed word
$\mathsf w$ is admissible at $x$, then $\det D\mathsf w(x)=1$.
\end{lemma}

\begin{proof}
In a reduced composable word two letters $S^{\pm1}$ are never adjacent ($SS$ and
$S^{-1}S^{-1}$ are not composable, $SS^{-1}$ and $S^{-1}S$ are cancelled), and letters $f_1^i$,
$f_2^j$ are never adjacent (the ring changes only at the letters $S^{\pm1}$). So the image of
a reduced composable word is an alternating product of syllables from distinct factors, which
determines the word, and the proof of Lemma~\ref{lem:wd-group} applies. Along a composable word
the ring changes from $1$ to $2$ exactly at the letters $S$ and from $2$ to $1$ exactly at the
letters $S^{-1}$; in a closed word they are equally many, say $n$, and since $\det Df_i^j=1$,
$\det DS=J$ and $\det DS^{-1}=J^{-1}$, we get $\det D\mathsf w(x)=J^nJ^{-n}=1$.
\end{proof}

\subsection{Fixed points of words on the minimal set}\label{ss:wd-fixed}

\begin{lemma}[saddle type]\label{lem:wd-saddle}
Assume \ref{K1}. Let\/ $\mathsf w$ be a nontrivial word, admissible at $x\in\Gamma$, with
$\mathsf w(x)=x$, such that $\mathsf w$ is admissible at every point of an open arc $I\ni x$
of\/ $\Gamma$ and maps $I$ into $\Gamma$ preserving the orientation of\/ $\Gamma$. Then $x$ is
a hyperbolic fixed point of\/ $\mathsf w$ with positive eigenvalues, and it is an isolated
fixed point of\/ $\mathsf w$.
\end{lemma}

\begin{proof}
Let $x=\iota(a_0)$ and $\tilde x=(a_0,\chi(a_0))\in\R^2$. Choose a lift $\tilde{\mathsf w}$ of
$\mathsf w$ to a neighbourhood of $\tilde x$ with $\tilde{\mathsf w}(\tilde x)=\tilde x$; it
is $C^1$ and $P=D\tilde{\mathsf w}(\tilde x)=D\mathsf w(x)$ has determinant $1$
(Lemma~\ref{lem:wd-adm}(a)). Shrinking $I$ we may assume $I=\iota((a_0-\eps_0,a_0+\eps_0))$,
with $(b,\chi(b))$ in the domain of $\tilde{\mathsf w}$ for $|b-a_0|<\eps_0$. Let
$\tau:(a_0-\eps_0,a_0+\eps_0)\to\R$ be the continuous lift of $\mathsf w|_I$ with
$\tau(a_0)=a_0$; it is strictly increasing. The points $\tilde{\mathsf w}(b,\chi(b))$ and
$(\tau(b),\chi(\tau(b)))$ both lie over $\mathsf w(\iota(b))=\iota(\tau(b))$, they differ by
$(m(b),0)$ with $m(b)\in\Z$ depending continuously on $b$, and $m(a_0)=0$; hence
\begin{equation}\label{eq:wd-lift}
 \tilde{\mathsf w}(b,\chi(b))=(\tau(b),\chi(\tau(b))),\qquad|b-a_0|<\eps_0 .
\end{equation}

For $0<s<\eps_0$ let $v(s)=(s,\chi(a_0+s)-\chi(a_0))$ and $c(s)=v(s)/|v(s)|$, the unit
vector of the right chord of\/ $\Gamma$ at $x$. Let $\Theta$ be the set of limit points of $c(s)$ as
$s\to0+$, that is, $\Theta=\bigcap_{\eps>0}\overline{\{c(s):0<s<\eps\}}$, a nonempty compact
subset of the unit circle $S^1\subset\R^2$. Since $|\chi(a_0+s)-\chi(a_0)|\le Ls$, every
$u\in\Theta$ has first component $u_1\ge(1+L^2)^{-1/2}>0$. Hence
\begin{equation}\label{eq:wd-halfplane}
 \Theta\subset\{u\in S^1:u_1>0\},\qquad\text{in particular }u\in\Theta\Rightarrow
 -u\notin\Theta .
\end{equation}

Let $\hat P(u)=Pu/|Pu|$, a homeomorphism of $S^1$; note that $\widehat{AB}=\hat A\circ\hat B$
for invertible matrices $A,B$. We claim $\hat P(\Theta)\subset\Theta$. Put
$\sigma(s)=\tau(a_0+s)-a_0$; then $\sigma(s)>0$ for $s>0$ and $\sigma(s)\to0$ as $s\to0+$.
By \eqref{eq:wd-lift}, $v(\sigma(s))=\tilde{\mathsf w}(\tilde x+v(s))-\tilde x=Pv(s)+r(s)$
with $|r(s)|/|v(s)|\to0$ as $s\to0+$, because $\tilde{\mathsf w}$ is differentiable at
$\tilde x$, $v(s)\ne0$ and $|v(s)|\le(1+L^2)^{1/2}s\to0$. Dividing by $|v(s)|$,
\[
 c(\sigma(s))=\frac{Pc(s)+r(s)/|v(s)|}{|Pc(s)+r(s)/|v(s)||},\qquad
 |Pc(s)|\ge\|P^{-1}\|^{-1}>0 ,
\]
and since $u\mapsto u/|u|$ is uniformly continuous on $\{|u|\ge\|P^{-1}\|^{-1}/2\}$, we get
$c(\sigma(s))-\hat P(c(s))\to0$ as $s\to0+$. If $u\in\Theta$ and $c(s_n)\to u$ with
$s_n\to0+$, then $\sigma(s_n)\to0+$ and $c(\sigma(s_n))\to\hat P(u)$, so $\hat P(u)\in\Theta$.

The eigenvalues of $P$ are $\lambda,\lambda^{-1}$. If they are not real, they are complex
conjugate with product $1$, so $\lambda=e^{i\theta}$, $0<\theta<\pi$. If they are real and
$|\lambda|=1$, they equal $1$ or $-1$, roots of unity. By \ref{K1} there remain three cases:
(i) $\lambda=e^{i\theta}$ with $\theta/2\pi\notin\Q$; (ii) $\lambda<0$, $\lambda\ne-1$;
(iii) $\lambda>0$, $\lambda\ne1$.

Case (i). Let $P(\xi+i\eta)=e^{i\theta}(\xi+i\eta)$ with $\xi,\eta\in\R^2$. Then $\xi,\eta$ are
linearly independent (otherwise $\xi+i\eta$ would be a complex multiple of a real vector and
$e^{i\theta}$ would be real), and in the basis $(\xi,\eta)$ the matrix of $P$ is the rotation
$R$ by the angle $-\theta$. So $P=QRQ^{-1}$ with $Q$ invertible, and $\hat P=\hat Q\hat R\hat
Q^{-1}$. The compact set $\Theta'=\hat Q^{-1}(\Theta)\ne\varnothing$ satisfies
$\hat R(\Theta')\subset\Theta'$; since $\hat R$ is the rotation of $S^1$ by an angle which is
an irrational multiple of $2\pi$, the forward orbit of each point is dense (last assertion of
Lemma~\ref{lem:wd-minimal}), so $\Theta'=S^1$ and $\Theta=S^1$, contrary to
\eqref{eq:wd-halfplane}.

Case (ii). Let $\lambda_u,\lambda_s$ be the eigenvalues with $\lambda_u<-1<\lambda_s<0$ and
$e_u,e_s$ unit eigenvectors. Take $u\in\Theta$. If $u=\pm e_s$, then
$\hat P(u)=-u\in\Theta$, contrary to \eqref{eq:wd-halfplane}. Otherwise
$u=\alpha e_u+\beta e_s$ with $\alpha\ne0$, and
$P^nu/(|\alpha||\lambda_u|^n)=\sign(\alpha)(\sign\lambda_u)^ne_u+o(1)$; hence
$\hat P^{2n}(u)\to\sign(\alpha)e_u$ and $\hat P^{2n+1}(u)\to-\sign(\alpha)e_u$. Since $\Theta$
is closed and $\hat P$-invariant, both $e_u$ and $-e_u$ belong to $\Theta$, contrary to
\eqref{eq:wd-halfplane}.

So case (iii) holds: $x$ is hyperbolic with positive eigenvalues. Since $1$ is not an
eigenvalue, $D(\tilde{\mathsf w}-\id)(\tilde x)$ is invertible and by the inverse function
theorem $\tilde{\mathsf w}(\tilde y)\ne\tilde y$ for $\tilde y\ne\tilde x$ near $\tilde x$;
hence $x$ is an isolated fixed point of\/ $\mathsf w$.
\end{proof}

\begin{proposition}[no fixed points on the minimal set]\label{prop:wd-fixed}
Assume \ref{K1}, \ref{K2}. Let\/ $\mathsf w$ be a nontrivial word and $I\subset\Gamma$ an
open arc such that $\mathsf w$ is admissible at every point of\/ $I$ and\/
$\mathsf w(I)\subset\Gamma$. Then $\mathsf w$ has no fixed point in $I\cap\cM$.
\end{proposition}

\begin{proof}
Suppose that $x\in I\cap\cM$ and $\mathsf w(x)=x$. By Lemma~\ref{lem:wd-arcs},
$\mathsf w|_I$ is an increasing or decreasing homeomorphism of $I$ onto an open arc containing
$x$. Choose an open arc $J\ni x$, $J\subset I$, with $\mathsf w(J)\subset I$, and put
$\mathsf v=\mathsf w\mathsf w$. By Lemma~\ref{lem:wd-adm}(b), $\mathsf v$ is admissible on $J$;
$\mathsf v|_J=\mathsf w|_I\circ\mathsf w|_J$ is increasing, $\mathsf v(J)\subset\Gamma$,
$\mathsf v(x)=x$, and $\mathsf v$ is nontrivial by Lemma~\ref{lem:wd-group}. By
Lemma~\ref{lem:wd-saddle}, $x$ is a hyperbolic and isolated fixed point of\/ $\mathsf v$.

Let $x=\iota(a_0)$. Shrinking $J$ we may assume $J=\iota((a_0-\eps_0,a_0+\eps_0))$ and that
$x$ is the only fixed point of\/ $\mathsf v$ in $J$. Let $\tau$ be the continuous lift of
$\mathsf v|_J$ with $\tau(a_0)=a_0$, a strictly increasing function on
$(a_0-\eps_0,a_0+\eps_0)$. By Lemma~\ref{lem:wd-minimal}(f), $\cM$ accumulates at $x$ from the
right or from the left; we treat the right side, the left one being symmetric (reverse all
inequalities). The continuous function $\tau(b)-b$ has no zero on $(a_0,a_0+\eps_0)$, hence a
constant sign there. We construct $\eps'>0$ and a word $\mathsf u\in\{\mathsf v,\mathsf
v^{-1}\}$ such that, with $J_+=\iota((a_0,a_0+\eps'))$, all the powers $\mathsf u^k$ are
admissible at every $y\in J_+$, $\mathsf u^k(y)\in J_+$ and $\mathsf u^k(y)\to x$.

If $\tau(b)<b$ on $(a_0,a_0+\eps_0)$, let $\eps'=\eps_0$ and $\mathsf u=\mathsf v$. For
$b\in(a_0,a_0+\eps')$ we have $a_0=\tau(a_0)<\tau(b)<b$; so $\mathsf v$ maps $J_+$ into
$J_+\subset J$, all powers are admissible on $J_+$ (Lemma~\ref{lem:wd-adm}(b)), and
$\tau^k(b)$ decreases to a limit $b_*\in[a_0,b)$ with $\tau(b_*)=b_*$, whence $b_*=a_0$.

If $\tau(b)>b$ on $(a_0,a_0+\eps_0)$, choose $\eps'\in(0,\eps_0)$ with
$[a_0,a_0+\eps']\subset\tau((a_0-\eps_0,a_0+\eps_0))$, and let $\mathsf u=\mathsf v^{-1}$. By
Lemma~\ref{lem:wd-adm}(c), $\mathsf u$ is admissible on $\mathsf v(J)\supset J_+$ and acts
there as $\iota\circ\tau^{-1}\circ\iota^{-1}$. For $b\in(a_0,a_0+\eps')$ let
$b'=\tau^{-1}(b)\in(a_0-\eps_0,a_0+\eps_0)$; then $b'>a_0$ because $\tau(b')=b>a_0=\tau(a_0)$,
and $b'<b$, since $b'\ge b$ would give $b'\in(a_0,a_0+\eps_0)$ and $\tau(b')>b'\ge b$. So
$\tau^{-1}$ maps $(a_0,a_0+\eps')$ into itself, and as before
its iterates decrease to its only fixed point $a_0$ in $[a_0,a_0+\eps')$.

In both cases $\mathsf u$ is nontrivial (Lemma~\ref{lem:wd-group}), admissible at $x$, and $x$
is a hyperbolic fixed point of\/ $\mathsf u$, because $D\mathsf v^{-1}(x)=D\mathsf v(x)^{-1}$.
The set $J_+\cap\cM$ is nonempty (accumulation from the right) and open in $\cM$; by
Lemma~\ref{lem:wd-minimal}(b) there is $n$ with $x'=f^n(x)\in J_+$, and $n\ne0$, $x'\ne x$,
since $x\notin J_+$. The word $\mathsf u'=f^n\mathsf wf^{-n}$ is nontrivial
(Lemma~\ref{lem:wd-group}), admissible at $x'$ (the intermediate points are $f^{-n}(x')=x$,
the intermediate points of $\mathsf w$ at $x$, and $\mathsf w(x)=x$), and
$\mathsf u'(x')=x'$. The words $\mathsf u$, $\mathsf u'$ and the points $x\ne x'$ contradict
\ref{K2}.
\end{proof}

\begin{lemma}[two rings]\label{lem:wd-closed}
In the setting of two rings assume \ref{K1}, \ref{K2} for closed words. Then
Lemma~\ref{lem:wd-saddle} and Proposition~\ref{prop:wd-fixed} hold for words closed on ring
$i$, with $\Gamma$, $\cM$ replaced by $\Gamma_i$, $\cM_i$.
\end{lemma}

\begin{proof}
In the proof of Lemma~\ref{lem:wd-saddle} the word enters only through $\det D\mathsf w(x)=1$,
which holds by Lemma~\ref{lem:wd-closed-group}, and through \ref{K1}. In the proof of
Proposition~\ref{prop:wd-fixed} the words $\mathsf w\mathsf w$, $(\mathsf w\mathsf w)^{-1}$
and $f_i^n\mathsf wf_i^{-n}$ are closed on ring $i$ and nontrivial by
Lemma~\ref{lem:wd-closed-group}; Lemma~\ref{lem:wd-minimal} is applied to $(f_i,\Gamma_i)$.
Nothing else changes.
\end{proof}

\subsection{Coincidence arcs}\label{ss:wd-arc}

\begin{lemma}[membership in the minimal set]\label{lem:wd-member}
Assume \ref{K1}, \ref{K2}. Let $T\in\{S,S^{-1}\}$ and let $I\subset\Gamma$ be an open arc
contained in the domain of $T$ with $T(I)\subset\Gamma$. If $x\in I\cap\cM$, then
$T(x)\in\cM$.
\end{lemma}

\begin{proof}
Suppose $x\in I\cap\cM$ and $T(x)\in G$, a gap. Choose a closed arc $B\subset I$ with $x$ in
its interior $\Int B$ and $T(B)\subset G$, and $\eta\in(0,1/8)$ such that the closed arc of
length $4\eta$ centred at $x$ lies in $\Int B$. Let $e$ be an end point of\/ $\bar G$; it lies
in $\cM$ by Lemma~\ref{lem:wd-minimal}(d). By Lemma~\ref{lem:wd-minimal}(e) there is $N_1$ such
that $f^n(\bar G)$ has length less than $\eta$ for $|n|\ge N_1$, and by
Lemma~\ref{lem:wd-minimal}(b) there are integers $n_2>n_1\ge\max(N_1,1)$ such that $f^{n_i}(e)$ lies
at distance less than $\eta$ from $x$ along $\Gamma$ (distances along $\Gamma$ are measured in
the parameter $b$, i.e.\ by the distance of the projections to $\T$). Then every point of the
closed arc $f^{n_i}(\bar G)$, which contains $f^{n_i}(e)$, lies at distance less than $2\eta$
from $x$;
so $f^{n_i}(\bar G)\subset\Int B$, and $f^{n_1}(\bar G)\cap f^{n_2}(\bar G)=\varnothing$.

Let $T_i=f^{n_i}T$ (a word of two letters) and $\mathsf d_i=T_iT_i$. By
Lemma~\ref{lem:wd-adm}, $T_i$ is admissible on $B$ and $T_i(B)\subset f^{n_i}(G)\subset
\Int B$. Hence $\mathsf d_i$ and all its powers are admissible on $B$; $T_i|_B$ is monotone
(Lemma~\ref{lem:wd-arcs}), so $\mathsf d_i|_B$ is an increasing map of $B$ into
$T_i(B)\subset\Int B$, and $\mathsf d_1(B)\cap\mathsf d_2(B)=\varnothing$. In the parameter of
$B=\iota([b_0,b_1])$ the lift of $\mathsf d_i$ maps $[b_0,b_1]$ into $(b_0,b_1)$, so by the
intermediate value theorem $\mathsf d_2$ has a fixed point $p_2\in\mathsf d_2(B)$. The
sequence $\mathsf d_1^k(p_2)$ is monotone in $B$ (because $\mathsf d_1|_B$ is increasing) and
converges to a fixed point $p_1$ of\/ $\mathsf d_1$, which lies in the compact set
$\mathsf d_1(B)$; thus $p_1\ne p_2$. The word $\mathsf d_1$ is nontrivial (it is reduced and
nonempty, as $n_1\ge1$), admissible on the open arc $\Int B\ni p_1$, and maps it increasingly
into $\Gamma$; by Lemma~\ref{lem:wd-saddle}, $p_1$ is a hyperbolic fixed point of\/
$\mathsf d_1$. The nontrivial word $\mathsf d_2$ is admissible at $p_2$ and fixes it, and all
powers $\mathsf d_1^k$ are admissible at $p_2$ with $\mathsf d_1^k(p_2)\to p_1$. This
contradicts \ref{K2}.
\end{proof}

\begin{proposition}[coincidence arc, one ring]\label{prop:wd-arc}
Assume \ref{K1}, \ref{K2}. If $I\subset\Gamma\cap\mathcal D_S$ is an open arc with
$S(I)\subset\Gamma$, then $I\cap\cM=\varnothing$ and $S(I)\cap\cM=\varnothing$.
\end{proposition}

\begin{proof}
By Lemma~\ref{lem:wd-arcs}, $S|_I$ is a homeomorphism of $I$ onto the open arc
$S(I)\subset\mathcal D_S'$, and $S^{-1}$ maps $S(I)$ onto $I\subset\Gamma$. By
Lemma~\ref{lem:wd-member} applied to $(S,I)$ and to $(S^{-1},S(I))$,
\begin{equation}\label{eq:wd-member}
 x\in\cM\iff S(x)\in\cM\qquad(x\in I).
\end{equation}
So it suffices to prove $I\cap\cM=\varnothing$. Suppose $x\in I\cap\cM$. By continuity of
$H$ there is an open arc $\iota((\beta',\beta''))\subset I$ containing $x$ with
$\beta''-\beta'<1$ and $H(\beta'')-H(\beta')<1$. It contains infinitely many points of\/
$\cM$ (Lemma~\ref{lem:wd-minimal}(c)); choose three of them, $y_1<y_2<y_3$, and let
$K=\iota([\beta_0,\beta_1])$, $\beta'<\beta_0<\beta_1<\beta''$, be the closed arc from $y_1$ to
$y_3$. Then $\beta_1-\beta_0<1$ and $H(\beta_1)-H(\beta_0)<1$. Put $t_0=H(\beta_0)$,
$t_1=H(\beta_1)$. Then
$t_0<t_1$: otherwise $H$ would be constant on $[\beta_0,\beta_1]$ and the fibre of $h(y_1)$
would contain three points of\/ $\cM$, contrary to Lemma~\ref{lem:wd-minimal}(d). Since
$t_1-t_0<1$, two points $\iota(b),\iota(b')$ of\/ $K$ ($b,b'\in[\beta_0,\beta_1]$) have the
same image under $h$ if and only if $H(b)=H(b')$, and for $t\in(t_0,t_1)$ the fibre
$h^{-1}(t\bmod1)=\iota(H^{-1}(t))$ is contained in $\Int K=\iota((\beta_0,\beta_1))$.

\emph{Step 1: $\Delta=h-h\circ S$ is constant on the fibres of $h|_K$.} Let $y=\iota(b)$,
$y'=\iota(b')$, $b<b'$, be points of\/ $K$ with $h(y)=h(y')$. Then $H$ is constant on
$[b,b']$, so $\iota((b,b'))$ lies in the interior of a fibre, i.e.\ in a gap, and contains no
point of\/ $\cM$. By \eqref{eq:wd-member} the open arc $S(\iota((b,b')))$ contains no point
of\/ $\cM$; being connected, it lies in a gap $G''$, and its end points $S(y)$, $S(y')$ lie in
$\bar G''$, on which $h$ is constant. Hence $h(S(y))=h(S(y'))$ and $\Delta(y)=\Delta(y')$.

Let $\tilde\Delta:[\beta_0,\beta_1]\to\R$ be a continuous lift of $b\mapsto\Delta(\iota(b))$.
On each fibre $H^{-1}(t)\cap[\beta_0,\beta_1]$, an interval, $\tilde\Delta$ is continuous
with values in one coset of\/ $\Z$, hence constant. So $\tilde\Delta=\delta\circ H$ for a
function $\delta:[t_0,t_1]\to\R$, which is continuous because
$H:[\beta_0,\beta_1]\to[t_0,t_1]$ is a closed continuous surjection: for closed
$F\subset\R$, $\delta^{-1}(F)=H(\tilde\Delta^{-1}(F))$ is closed.

\emph{Step 2: $\delta$ is constant.} Suppose it is not. Then $\delta$ is not constant on
$(t_0,t_1)$, so $\delta((t_0,t_1))$ is an interval with nonempty interior, and by the density
of\/ $\Z+\rot\Z$ (Lemma~\ref{lem:wd-minimal}) there are $t_*\in(t_0,t_1)$ and $j,m\in\Z$ with
$\delta(t_*)=j\rot+m$. Let $F_*=h^{-1}(t_*\bmod1)\subset\Int K$. For $y\in F_*$ we have
$h(S(y))=t_*-j\rot$ and hence $h(f^jS(y))=t_*$. So the word $\mathsf t=f^jS$ (read
$\mathsf t=S$ if $j=0$), which is nontrivial, admissible on $I$ and maps $I$ into $\Gamma$,
satisfies $\mathsf t(F_*)\subset F_*$. If $F_*$ is a point $y_*$, then $y_*\in\cM$
(Lemma~\ref{lem:wd-minimal}(d)) and $\mathsf t(y_*)=y_*$, contrary to
Proposition~\ref{prop:wd-fixed}. If $F_*$ is the closure of a gap with end points $e,e'$,
then $F_*\cap\cM=\{e,e'\}$ and $\mathsf t$ maps $\{e,e'\}$ into itself, by
\eqref{eq:wd-member} and $f^j(\cM)=\cM$; being injective, $\mathsf t$ permutes $\{e,e'\}$,
so $\mathsf t\mathsf t(e)=e$. Since $\mathsf t(e)\in F_*\subset I$, there is an open arc
$I_e\ni e$ with $\mathsf t(I_e)\subset I$; the nontrivial word $\mathsf t\mathsf t$ is
admissible on $I_e$, maps $I_e$ into $\Gamma$ and fixes $e\in\cM$, contrary to
Proposition~\ref{prop:wd-fixed}.

\emph{Step 3: $\delta$ constant is impossible.} Let $\delta\equiv c$, so that
$h(S(y))=h(y)-c$ for $y\in K$. Let $V\subset\Int K$ be an open arc containing $y_2$. By
Lemma~\ref{lem:wd-minimal}(b) there is $j\ne0$ with $f^j(y_2)\in V$; let $V'\ni y_2$ be an open
arc with $V'\subset V$ and $f^j(V')\subset V$. For $z\in V'$, since $z,f^j(z)\in K$,
\[
 h(Sf^j(z))=h(f^j(z))-c=h(z)+j\rot-c=h(S(z))+j\rot=h(f^jS(z)).
\]
Write $V'=\iota((b,b'))$, $b'-b<1$. As $y_2\in V'\cap\cM$, $h$ is not constant on $V'$ (else
$y_2$ would lie in a gap), so $H(b)<H(b')$, and for $t\in(H(b),H(b'))$ the fibre
$\iota(H^{-1}(t))$ lies in $V'$. The set of these $t$ is uncountable, while the $t$ for which
the fibre of $t$ or of $t+j\rot-c$ is not a point form a countable set
(Lemma~\ref{lem:wd-minimal}(a)). Choose $t$ outside it and let $z$ be the point with
$h(z)=t$; then $z\in V'\cap\cM$, and $Sf^j(z)$ and $f^jS(z)$ lie in the one-point fibre of
$t+j\rot-c$, so $Sf^j(z)=f^jS(z)$. Consider the reduced, hence nontrivial, word
$\mathsf c=S^{-1}f^{-j}Sf^j$. It is admissible at $z$ with the intermediate points $f^j(z)\in
V\subset\mathcal D_S$, $Sf^j(z)$, $f^{-j}Sf^j(z)=S(z)\in S(I)\subset\mathcal D_S'$, and
$\mathsf c(z)=S^{-1}S(z)=z$. The map $y\mapsto f^{-j}Sf^j(y)$ is defined and continuous on $V'$
with values in $\Gamma$ and takes the value $S(z)$ in the open arc $S(I)$ at $z$; so there is
an open arc $I_z\ni z$, $I_z\subset V'$, on which $\mathsf c$ is admissible with
$\mathsf c(I_z)\subset S^{-1}(S(I))=I\subset\Gamma$. This contradicts
Proposition~\ref{prop:wd-fixed}. Hence $I\cap\cM=\varnothing$.
\end{proof}

\begin{proposition}[two rings]\label{prop:wd-two}
In the setting of two rings, assume that\/ $\Gamma_1$, $\Gamma_2$ are minimal
\textup{(}$\cM_i=\Gamma_i$\textup{)} and that \ref{K1}, \ref{K2} hold for the closed words of
the two rings. Then there is no open arc $I\subset\Gamma_1\cap\mathcal D_S$ with
$S(I)\subset\Gamma_2$.
\end{proposition}

\begin{proof}
Since $\cM_i=\Gamma_i$, there are no gaps, so by Lemma~\ref{lem:wd-minimal}(d) the maps
$h_i:\Gamma_i\to\T$ are injective; they are surjective (as $H$ is), hence homeomorphisms with
$h_i\circ f_i=h_i+\rot_i$; we use them as coordinates, in which $f_i^n$ is
the rotation by $n\rot_i$. Suppose $I$ is an open arc with $I\subset\mathcal D_S$ and
$S(I)\subset\Gamma_2$; by Lemma~\ref{lem:wd-arcs}, $S(I)$ is an open arc of $\Gamma_2$ and
$S|_I$ a homeomorphism onto it. Choose an open arc $I_1$ with $\bar I_1\subset I$ and
$h_1(\bar I_1)$ the image of an interval $[\tau_0,\tau_1]$, $0<\tau_1-\tau_0<1$. The compact
arc $h_2(S(\bar I_1))$ lies in the open arc $h_2(S(I))$, so there is $\eta>0$ such that the
$\eta$-neighbourhood of the former lies in the latter. By Lemma~\ref{lem:wd-minimal} there is
$j\ne0$ with $\|j\rot_2\|<\eta$ ($\|\cdot\|$ is the distance to $\Z$); then
$f_2^j(S(\bar I_1))\subset S(I)$. The closed word $g=S^{-1}f_2^jS$ is reduced, nonempty, and
admissible on $\bar I_1$ with $g(\bar I_1)\subset I\subset\Gamma_1$. Let
$\tilde g:[\tau_0,\tau_1]\to\R$ be a continuous lift of $h_1\circ g\circ h_1^{-1}$ and
$\delta(t)=\tilde g(t)-t$.

\emph{Case 1: $\delta$ is not constant.} Then $\delta((\tau_0,\tau_1))$ is an interval with
nonempty interior, and by the density of\/ $\Z+\rot_1\Z$ there are $t_*\in(\tau_0,\tau_1)$
and $k,m\in\Z$ with $\delta(t_*)=-k\rot_1+m$. The point $x_*=h_1^{-1}(t_*\bmod1)\in I_1$
satisfies $h_1(f_1^kg(x_*))=t_*-k\rot_1+k\rot_1=t_*$, i.e.\ $f_1^kg(x_*)=x_*$. The closed word
$f_1^kg=f_1^kS^{-1}f_2^jS$ (read $g$ if $k=0$) is reduced and nonempty, admissible on $I_1$,
and maps $I_1$ into $\Gamma_1$; its fixed point $x_*\in I_1\cap\cM_1$ contradicts
Proposition~\ref{prop:wd-fixed} in the form of Lemma~\ref{lem:wd-closed}.

\emph{Case 2: $\delta\equiv c$.} Choose $\tau_0<\tau_0'<\tau_1'<\tau_1$, let
$\mu=\min(\tau_0'-\tau_0,\tau_1-\tau_1')$, choose $l\ne0$ with $\|l\rot_1\|<\mu$ and
$\lambda\in(-\mu,\mu)$ with $\lambda\equiv l\rot_1$, and put $R=f_1^l$. Let
$Y=h_1^{-1}(\iota_\T((\tau_0',\tau_1')))$, where $\iota_\T:\R\to\T$ is the projection. For
$y\in Y$ with $h_1(y)=t\bmod1$, $t\in(\tau_0',\tau_1')$, we have $t+\lambda\in(\tau_0,
\tau_1)$, so $R(y)\in\bar I_1$ and
\[
 h_1(gR(y))=t+\lambda+c=h_1(Rg(y))\pmod1,\qquad\text{hence}\quad gR(y)=Rg(y).
\]
Consider the closed word $\mathsf c=S^{-1}f_2^{-j}Sf_1^{-l}S^{-1}f_2^jSf_1^l$; it is reduced
because $j,l\ne0$, hence nontrivial. It is admissible at every $y\in Y$: the first four letters
form $gR$, admissible at $y$ since $R(y)\in\bar I_1$; then $f_1^{-l}$ sends $gR(y)=Rg(y)$ to
$g(y)\in I$; the last three letters form $g^{-1}=S^{-1}f_2^{-j}S$, and at $g(y)$ the
intermediate points are $Sg(y)=f_2^jS(y)\in\Gamma_2$, $f_2^{-j}f_2^jS(y)=S(y)\in S(I)\subset
\mathcal D_S'$, and finally $S^{-1}S(y)=y$. So $\mathsf c$ is admissible on the open arc $Y$,
maps it into $\Gamma_1$, and fixes every point of\/ $Y\subset\cM_1$. This contradicts
Proposition~\ref{prop:wd-fixed} in the form of Lemma~\ref{lem:wd-closed}.
\end{proof}

\subsection{Singular images}\label{ss:wd-singular}

A \emph{compact embedded $C^1$ arc} is a set $A=\gamma([0,1])\subset\mathbb A$, where
$\gamma$ is an injective $C^1$ map with $\gamma'(s)\ne0$ for all $s$; then $\gamma$ is a
homeomorphism onto $A$, its \emph{end points} are $\gamma(0),\gamma(1)$, and
$T_{\gamma(s)}A=\R\gamma'(s)$.

\begin{proposition}[singular images are nowhere dense]\label{prop:wd-singular}
Let $A\subset\mathcal D_f$ be a compact embedded $C^1$ arc such that there are no points
$y\ne y'$ of\/ $A$ and no $l\in\Z\setminus\{0\}$ with $f^l(y)=y'$ \textup{(}all the
intermediate iterates being defined\textup{)} and $Df^l(y)\,T_yA=T_{y'}A$. Then $A\cap\cM$ is
nowhere dense in $\cM$. It suffices that the hypothesis hold for $y,y'\in A\cap\cM$.
\end{proposition}

\begin{proof}
The set $A\cap\cM$ is closed in $\cM$. Suppose it contains a nonempty set $O$ open in $\cM$.
Since $\cM$ is perfect, $O$ is infinite, and $O'=O\setminus\{\gamma(0),\gamma(1)\}$ is
nonempty and open in $\cM$. Take $x\in O'$. By Lemma~\ref{lem:wd-minimal}(b) there is $l\ne0$
with $f^l(x)\in O'$, and $f^l(x)\ne x$ because $h(f^l(x))=h(x)+l\rot\ne h(x)$. The set
$O''=O'\cap f^{-l}(O')$ is open in $\cM$ ($f^l|_\cM$ is a homeomorphism of $\cM$) and contains
$x$; since $\cM$ is perfect there are $x_n\in O''\setminus\{x\}$ with $x_n\to x$. Then $x_n$,
$x$, $f^l(x_n)$, $f^l(x)$ lie in $A$, $f^l(x_n)\ne f^l(x)$ and $f^l(x_n)\to f^l(x)$.

Write $x=\gamma(s_0)$, $x_n=\gamma(s_n)$, with $s_0\in(0,1)$; since $\gamma$ is a
homeomorphism onto $A$, $s_n\to s_0$, and in a local lift
$\gamma(s_n)-\gamma(s_0)=(s_n-s_0)(\gamma'(s_0)+o(1))$. Hence the lines spanned by
$x_n-x$ converge to $T_xA$ in the projective line. In the same way the lines spanned by
$f^l(x_n)-f^l(x)$ converge to $T_{f^l(x)}A$. On the other hand $f^l$ is admissible on a
neighbourhood of $x\in\Gamma$ (Lemma~\ref{lem:wd-adm}) and differentiable at $x$ with
invertible derivative, so $f^l(x_n)-f^l(x)=Df^l(x)(x_n-x)+o(|x_n-x|)$ and these lines converge
to $Df^l(x)\,T_xA$. Thus $Df^l(x)\,T_xA=T_{f^l(x)}A$ with $x\ne f^l(x)$ in $A\cap\cM$, contrary
to the hypothesis.
\end{proof}

\subsection{Connected sets of meetings}\label{ss:wd-meetings}

A \emph{meeting surface over the ring} is a triple $(\fM,\pi_-,\pi_+)$, where $\fM$ is a
$C^1$ manifold of dimension two (Hausdorff, second countable, without boundary) and
$\pi_\pm:\fM\to\mathcal D_f$ are $C^1$ maps with $\pi_+^*\omega=\pi_-^*\omega$. Its
\emph{singular set} $\Sigma(\fM)$ is the set of the points where $d\pi_-$ is not invertible;
since $d\pi_-(z)$ is invertible if and only if $(\pi_-^*\omega)_z\ne0$, this is also the set
where $d\pi_+$ is not invertible, and it is closed. A \emph{regular chart} is an open set
$\mathcal U\subset\fM\setminus\Sigma(\fM)$ on which $\pi_-$ and $\pi_+$ are injective; then
$\pi_\pm|_{\mathcal U}$ are diffeomorphisms onto open sets and
$S_{\mathcal U}=\pi_+\circ(\pi_-|_{\mathcal U})^{-1}:\pi_-(\mathcal U)\to\pi_+(\mathcal U)$ is
a branch, since $S_{\mathcal U}^*\omega=((\pi_-|_{\mathcal U})^{-1})^*\pi_+^*\omega=\omega$.
We write $\Sigma=\Sigma(\fM)$ and consider the hypotheses:
\begin{enumerate}[label=\textup{(M\arabic*)},leftmargin=*,start=2]
\item\label{M2} $\Sigma$ is empty or an embedded $C^1$ submanifold of\/ $\fM$ of dimension
 one;
\item\label{M3} there is a closed discrete set $\Sigma_0\subset\Sigma$ such that the
 restrictions of $\pi_-$ and $\pi_+$ to $\Sigma\setminus\Sigma_0$ are immersions;
\item\label{M4} for each of the two maps $\pi=\pi_\pm$ there are no points $x\ne x'$ of\/
 $\Sigma\setminus\Sigma_0$ and no $l\in\Z\setminus\{0\}$ such that $f^l(\pi(x))=\pi(x')$
 \textup{(}all the intermediate iterates being defined\textup{)} and
 $Df^l(\pi(x))\,d\pi(T_x\Sigma)=d\pi(T_{x'}\Sigma)$.
\end{enumerate}
The hypotheses \ref{M4}, \ref{K1}, \ref{K2} will be used in a local form. Let $\mathfrak O$
be an open cover of\/ $\fM$. We say that \ref{M4} holds \emph{locally}, with respect to
$\mathfrak O$, if it holds for the pairs of points $x\ne x'$ which lie in one member of\/
$\mathfrak O$, and that \ref{K1}, \ref{K2} hold \emph{locally} if they hold for $f$ and for
the branch $S_{\mathcal U}$ of every regular chart\/ $\mathcal U$ which is contained in a
member of\/ $\mathfrak O$. The local form is the appropriate one when the surface has a
symmetry: if\/ $T$ is a diffeomorphism of\/ $\fM$ with $\pi_\pm\circ T=f^{-1}\circ\pi_\pm$,
as in Section~\ref{sec:passage} \textup{(}Figure~\ref{fig:meetings}\textup{)}, then
$T(\Sigma)=\Sigma$, because $d\pi_-(Tz)\,dT(z)=Df^{-1}(\pi_-(z))\,d\pi_-(z)$ with invertible
$dT(z)$ and $Df^{-1}$; hence for $x\in\Sigma$ and $x'=Tx$ the relations of \ref{M4} hold with
$l=-1$, and for a regular chart of the form $\mathcal U=B\cup TB$ the word
$fS_{\mathcal U}f^{-1}S_{\mathcal U}^{-1}$ is the identity near the points of $\pi_+(B)$;
so the hypotheses can hold only for pairs of points and for charts which are small with
respect to $T$.

\input{figures/fig-meetings}

\begin{lemma}[components of compact sets]\label{lem:wd-qc}
Let $X$ be a compact Hausdorff space and $x\in X$. The component of $x$ in $X$ is the
intersection $Q$ of all the subsets of $X$ which are open and closed and contain $x$.
\end{lemma}

\begin{proof}
The component $C_x$ of $x$ is contained in every open and closed set containing $x$, so
$C_x\subset Q$. It suffices to show that $Q$ is connected. Suppose $Q=A\cup B$ with $A$, $B$
disjoint, closed in $Q$ (hence in $X$), and $x\in A$. Since $X$ is normal, there are disjoint
open sets $U_A\supset A$, $U_B\supset B$. The compact set $X\setminus(U_A\cup U_B)$ is covered
by the open sets $X\setminus W$, $W$ open and closed with $x\in W$; so finitely many of them
cover it, and the intersection $W$ of the corresponding sets is open and closed, contains $x$,
and lies in $U_A\cup U_B$. The set $W\cap U_A=W\setminus U_B$ is open and closed and contains
$x$, so $Q\subset W\cap U_A$ and $B\subset Q\cap U_B=\varnothing$.
\end{proof}

\begin{lemma}[boundary bumping]\label{lem:wd-bump}
Let $C$ be a compact connected Hausdorff space, $W\subset C$ an open set with
$W\ne C$, and $z\in W$. Then the component of $z$ in $\overline W$ meets
$\overline W\setminus W$.
\end{lemma}

\begin{proof}
Let $K$ be this component and suppose $K\cap(\overline W\setminus W)=\varnothing$. By
Lemma~\ref{lem:wd-qc} applied to $X=\overline W$, $K$ is the intersection of the sets $Q$ open
and closed in $\overline W$ with $z\in Q$. The compact set $\overline W\setminus W$ is covered
by the complements of these sets, hence by finitely many of them, and the intersection $Q$ of
the corresponding finitely many sets is open and closed in $\overline W$, contains $z$, and
lies in $W$. It is closed in $C$, and it is open in $C$ because it is open in $\overline W$
and contained in the set $W$, open in $C$. Since $z\in Q\subset W\ne C$, this contradicts
the connectedness of $C$.
\end{proof}

\begin{lemma}[connected sets in curves]\label{lem:wd-onedim}
Let $\Sigma$ be a Hausdorff topological manifold of dimension one and $C\subset\Sigma$ a
connected set with more than one point. Then $C$ has nonempty interior in $\Sigma$.
\end{lemma}

\begin{proof}
Suppose the interior of $C$ is empty. Let $p\in C$ and let $\phi:U\to(-1,1)$ be a chart with
$\phi(p)=0$. There are $r_-\in\phi^{-1}((-1/2,0))\setminus C$ and
$r_+\in\phi^{-1}((0,1/2))\setminus C$. The set $U'=\phi^{-1}((\phi(r_-),\phi(r_+)))$ is open,
and its closure lies in the compact, hence closed, set $\phi^{-1}([\phi(r_-),\phi(r_+)])
=U'\cup\{r_-,r_+\}$. So $C\cap U'$ is open and closed in $C$ and contains $p$, whence
$C\subset U'$. Then $\phi(C)$ is a connected subset of\/ $\R$ with more than one point, so it
contains an open interval $J$, and $\phi^{-1}(J)\subset C$ is open in $\Sigma$, a
contradiction.
\end{proof}

\begin{lemma}[regular points]\label{lem:wd-regular}
Let $(\fM,\pi_-,\pi_+)$ be a meeting surface over the ring, and assume that \ref{K1},
\ref{K2} hold locally with respect to an open cover $\mathfrak O$ of\/ $\fM$. Let
$C\subset\fM$ be compact
and connected with more than one point and $\pi_\pm(C)\subset\Gamma$. If
$z\in C\setminus\Sigma$, then $\pi_-(C)$ and $\pi_+(C)$ contain closed arcs, and each of the
points $\pi_-(z)$, $\pi_+(z)$ either lies in $\Gamma\setminus\cM$ or is an end point of a gap.
\end{lemma}

\begin{proof}
By the inverse function theorem there is an open neighbourhood $\mathcal U$ of $z$ on which
$\pi_-$ and $\pi_+$ are injective with invertible differentials; it is a regular chart, and
shrinking it we may assume that it lies in a member of\/ $\mathfrak O$ and that
$\pi_-(\mathcal U)$ and $\pi_+(\mathcal U)$ lie in open discs of radius $1/4$. Since $\fM$ is locally compact and $C$ has a point $z'\ne z$, there is an
open set $V\ni z$ with compact closure $\overline V\subset\mathcal U\setminus\{z'\}$. Apply
Lemma~\ref{lem:wd-bump} to $C$, $W=V\cap C$ and $z$: the component $K$ of $z$ in the closure of
$W$ in $C$, which lies in $\overline V$, meets $\overline V\setminus V$, so $K$ is a compact
connected subset of\/ $\mathcal U$ with more than one point. Since $\pi_\pm$ are injective on
$\mathcal U$, the sets $L_\pm=\pi_\pm(K)\subset\Gamma$ are compact, connected, with more than
one
point, and different from $\Gamma$ (the points $(0,\chi(0))$, $(1/2,\chi(1/2))$ of\/ $\Gamma$ are at
distance at least $1/2$, while any two points of\/ $L_\pm$ are at distance less than $1/2$);
by Lemma~\ref{lem:wd-arcs} they are closed arcs.
The branch $S_{\mathcal U}$ maps $L_-$ homeomorphically onto $L_+$, hence the open arc
$I=\Int L_-\subset\Gamma\cap\pi_-(\mathcal U)$ onto $\Int L_+\subset\Gamma$ (end points of a
closed arc are the points whose removal leaves it connected). By
Proposition~\ref{prop:wd-arc} for the branch $S_{\mathcal U}$, $\Int L_-$ and $\Int L_+$ do not
meet $\cM$. If $\pi_-(z)\in\cM$, then $\pi_-(z)$ is an end point of\/ $L_-$, the open arc
$\Int L_-$ adjacent to it lies in a gap $G$, and $\pi_-(z)\in\bar G\cap\cM$ is an end point
of\/ $G$ (Lemma~\ref{lem:wd-minimal}(d)). The same holds for $\pi_+(z)$.
\end{proof}

\begin{theorem}[connected sets of meetings]\label{thm:wd-compact}
Let $(\fM,\pi_-,\pi_+)$ be a meeting surface over the ring which satisfies \ref{M2},
\ref{M3} and, locally with respect to an open cover $\mathfrak O$ of\/ $\fM$, the
hypotheses \ref{M4}, \ref{K1}, \ref{K2}. Let $C\subset\fM$ be a compact connected set with
more than one point
such that $\pi_-(C)\subset\Gamma$ and $\pi_+(C)\subset\Gamma$. Then each of the sets
$\pi_-(C)$, $\pi_+(C)$ has more than one point and is contained in the closure of one gap
of\/ $\cM$. In particular there is no such $C$ if\/ $\cM=\Gamma$.
\end{theorem}

\begin{proof}
Let $\pi$ be one of the maps $\pi_\pm$.

\emph{$\pi(C)$ has more than one point.} If $C\not\subset\Sigma$ this follows from
Lemma~\ref{lem:wd-regular}. If $C\subset\Sigma$, then $\Sigma\ne\varnothing$ is a
one-dimensional manifold by \ref{M2}, and by Lemma~\ref{lem:wd-onedim} $C$ contains a nonempty
open subset $U$ of\/ $\Sigma$. The set $U$ contains a set homeomorphic to an open interval,
so it is not discrete and $U\not\subset\Sigma_0$; let $q\in U\setminus\Sigma_0$, an open
subset of\/ $\Sigma$, and take a $C^1$ parametrization
$\psi:(-\eps,\eps)\to U\setminus\Sigma_0$ of a neighbourhood of $q$ in $\Sigma$. By \ref{M3},
$(\pi\circ\psi)'\ne0$, so $\pi\circ\psi$ is not constant and $\pi(C)$ has more than one point.

\emph{A countable cover of the singular image.} Let $z\in\Sigma\setminus\Sigma_0$ and let
$\psi:(-\eps,\eps)\to\Sigma\setminus\Sigma_0$ be a $C^1$ parametrization of a neighbourhood of
$z$ in $\Sigma$ with $\psi(0)=z$, $\psi'\ne0$. By \ref{M3}, $(\pi\circ\psi)'(0)\ne0$; in a
local lift some coordinate of $\pi\circ\psi$ has nonzero derivative on an interval
$[-\eps',\eps']$, hence is strictly monotone there, and $\pi\circ\psi$ is injective on it;
moreover $(\pi\circ\psi)'\ne0$ on $(-\eps,\eps)$ by \ref{M3}. So
$\alpha_z=\psi([-\eps',\eps'])$ is a compact arc in $\Sigma\setminus\Sigma_0$, a
neighbourhood of
$z$ in $\Sigma$, which lies in a member of\/ $\mathfrak O$ if $\eps'$ is small, and $A_z=\pi(\alpha_z)\subset\mathcal D_f$ is a compact embedded $C^1$ arc
(parametrized by $\pi\circ\psi$ on $[-\eps',\eps']$) with
$T_{\pi(y)}A_z=d\pi(T_y\Sigma)$ for $y\in\alpha_z$. If $y\ne y'$ are points of\/ $A_z$ with
$f^l(y)=y'$ and $Df^l(y)\,T_yA_z=T_{y'}A_z$, $l\ne0$, then their preimages $x\ne x'$ in
$\alpha_z$ violate \ref{M4}. Hence $A_z$ satisfies the hypothesis of
Proposition~\ref{prop:wd-singular}, and $A_z\cap\cM$ is closed and nowhere dense in $\cM$.
Since $\fM$ is second countable, so is $\Sigma\setminus\Sigma_0$; hence it is Lindel\"of, and
countably many of the neighbourhoods $\alpha_z$, say $\alpha_{z_n}$, $n\ge1$, cover it. A
closed discrete subset of a
second countable space is countable, so $\Sigma_0$ is countable. Thus
\[
 \pi(\Sigma)=\bigcup_{n\ge1}A_{z_n}\cup\pi(\Sigma_0),
\]
where each $A_{z_n}\cap\cM$ is closed and nowhere dense in $\cM$, and each point of\/
$\pi(\Sigma_0)\cap\cM$ is closed and nowhere dense in $\cM$ because $\cM$ is perfect.

\emph{The trace of\/ $\pi(C)$ on $\cM$.} Let $E$ be the set of the end points of the gaps; it
is countable by Lemma~\ref{lem:wd-minimal}(d), and each of its points is nowhere dense in
$\cM$. Let $y\in\pi(C)\cap\cM$. If $y=\pi(z)$ for some $z\in C\setminus\Sigma$, then $y\in E$
by Lemma~\ref{lem:wd-regular}; otherwise $y\in\pi(C\cap\Sigma)$. Hence
\[
 \pi(C)\cap\cM\subset E\cup\bigcup_{n\ge1}(A_{z_n}\cap\cM)\cup(\pi(\Sigma_0)\cap\cM),
\]
a countable union of closed nowhere dense subsets of\/ $\cM$. The space $\cM$ is compact and
metrizable, hence a Baire space \cite[Theorem~8.4]{Kechris95}, so this union has empty interior
in $\cM$. Let $\Int\pi(C)$ be the interior of\/ $\pi(C)$ in $\Gamma$; the set
$\Int\pi(C)\cap\cM$ is open in $\cM$ and contained in the union, hence empty.

\emph{Conclusion.} The set $\pi(C)$ is compact, connected and has more than one point, so by
Lemma~\ref{lem:wd-arcs} it is $\Gamma$ or a closed arc. It is not $\Gamma$, since then
$\Int\pi(C)\cap\cM=\cM\ne\varnothing$. So $\pi(C)$ is a closed arc whose interior is an open
arc
disjoint from $\cM$; being connected, this open arc lies in one gap $G$, and $\pi(C)$, the
closure of its interior, lies in $\bar G$ \textup{(}Figure~\ref{fig:meetings}\textup{)}. If $\cM=\Gamma$ there are no gaps, so there is no
such $C$.
\end{proof}

In the proof, \ref{M4} was used only through Proposition~\ref{prop:wd-singular}, and therefore
only for points $x\ne x'$ of\/ $\Sigma\setminus\Sigma_0$ with $\pi(x),\pi(x')\in\cM$, lying
in one member of the cover. We call this weaker hypothesis \emph{\ref{M4} on $\cM$};
Theorem~\ref{thm:wd-compact} holds with \ref{M4} replaced by it.

\begin{remark}[change of the moments of reading]\label{rem:wd-reading}
Let $k_-,k_+\in\Z$ be fixed. We make precise in which sense the hypotheses and the conclusions
above are preserved when the labels $\pi_\pm$ are replaced by $f^{k_\pm}\circ\pi_\pm$.

(a) \emph{Words.} Let $S$ be a branch and let $S'$ be the restriction of the word
$f^{k_+}Sf^{-k_-}$ (letters $f^0$ omitted) to an open subset $\mathcal D_{S'}$ of its
admissible set; by Lemma~\ref{lem:wd-adm}, $S'$ is a branch. If \ref{K1}, \ref{K2} hold for
$f$ and $S$, they hold for $f$ and $S'$. Indeed, to a word $\mathsf w'$ in the letters
$S'^{\pm1}$, $f^j$ associate the word $\mathsf w$ in the letters $S^{\pm1}$, $f^j$ obtained by
substituting $f^{k_+}Sf^{-k_-}$ for $S'$ and $f^{k_-}S^{-1}f^{-k_+}$ for $S'^{-1}$. If
$\mathsf w'$ is admissible at $x$, then $\mathsf w$ is admissible at $x$ (a point of
$\mathcal D_{S'}$ is a point of admissibility of $f^{k_+}Sf^{-k_-}$, and by
Lemma~\ref{lem:wd-adm}(c) a point of $S'(\mathcal D_{S'})$ is a point of admissibility of
$f^{k_-}S^{-1}f^{-k_+}$), so that
$\mathsf w(x)=\mathsf w'(x)$ and $D\mathsf w(x)=D\mathsf w'(x)$ (precisely,
$\operatorname{adm}(\mathsf w')\subset\operatorname{adm}(\mathsf w)$, and the two maps agree on
the open set $\operatorname{adm}(\mathsf w')$, being compositions of the same maps). The
substitution of\/
$\mathsf w'^k$ is $\mathsf w^k$. Finally $[\mathsf w]=\theta([\mathsf w'])$, where $\theta$ is
the endomorphism of $G$ with $\theta(s)=t^{k_+}st^{-k_-}$, $\theta(t)=t$; it is an
automorphism,
with inverse $s\mapsto t^{-k_+}st^{k_-}$, $t\mapsto t$, so $\mathsf w$ is nontrivial if
$\mathsf w'$ is (Lemma~\ref{lem:wd-group}). Hence a violation of \ref{K1} or \ref{K2} by words
in $S'$ and $f$ yields a violation by the substituted words in $S$ and $f$, with the same
points.

(b) \emph{Meeting surfaces.} In this part the hypotheses \ref{M4}, \ref{K1}, \ref{K2} may be
understood globally or locally, with respect to a cover of\/ $\fM$ and to its trace on\/
$\fM'$; the arguments concern one pair of points, respectively one chart. Let
$(\fM,\pi_-,\pi_+)$ be a meeting surface, let $\fM'\subset\fM$
be the open set of the $z$ such that $f^{k_\pm}$ is admissible at $\pi_\pm(z)$ and
$f^{k_\pm}(\pi_\pm(z))\in\mathcal D_f$, and $\pi'_\pm=f^{k_\pm}\circ\pi_\pm$ on $\fM'$. Then
$(\fM',\pi'_-,\pi'_+)$ is a meeting surface, since $(f^{k})^*\omega=\omega$, and
$\Sigma(\fM')=\Sigma\cap\fM'$, since $Df^{k}$ is invertible. If $(\fM,\pi_\pm)$ satisfies
\ref{M2}, \ref{M3} (with $\Sigma_0$) and \ref{M4} on $\cM$, then $(\fM',\pi'_\pm)$ satisfies
\ref{M2}, \ref{M3} (with $\Sigma_0\cap\fM'$) and \ref{M4} on $\cM$. Only the last claim needs
an argument. Let $x\ne x'$ in $(\Sigma\setminus\Sigma_0)\cap\fM'$, $\pi=\pi_\pm$, $k=k_\pm$,
$\pi'=f^k\circ\pi$, with $\pi'(x),\pi'(x')\in\cM$, $f^l(\pi'(x))=\pi'(x')$ and
$Df^l(\pi'(x))\,d\pi'(T_x\Sigma)=d\pi'(T_{x'}\Sigma)$, $l\ne0$. Since $f^k$ is injective on
its admissible set and $f^{-k}$ maps $\cM$ onto $\cM$, we get $\pi(x)=f^{-k}(\pi'(x))\in\cM$
and $\pi(x')\in\cM$. Near the point $\pi(x)\in\Gamma$ all the iterates $f^m$, $|m|\le
|k|+|l|$, are defined and satisfy $f^{-k}\circ f^l\circ f^k=f^l$; hence
$f^l(\pi(x))=\pi(x')$ and, by the chain rule,
$Df^l(\pi(x))\,d\pi(T_x\Sigma)=Df^{-k}(\pi'(x'))\,Df^l(\pi'(x))\,d\pi'(T_x\Sigma)=
d\pi(T_{x'}\Sigma)$, which contradicts \ref{M4} on $\cM$ for $(\fM,\pi_\pm)$. A regular chart
$\mathcal U'$ of\/ $\fM'$ is a regular chart of\/ $\fM$ (injectivity of $\pi'_\pm$ implies
that of $\pi_\pm$), and its branch $\pi'_+\circ(\pi'_-|_{\mathcal U'})^{-1}$ is the
restriction of the word $f^{k_+}S_{\mathcal U'}f^{-k_-}$ to the open subset
$f^{k_-}(\pi_-(\mathcal U'))$ of its admissible set. By (a), \ref{K1}, \ref{K2} for $f$ and
$S_{\mathcal U'}$ imply them for $f$ and the new branch.

(c) \emph{Conclusions.} Under the hypotheses of Theorem~\ref{thm:wd-compact} for
$(\fM,\pi_\pm)$, let $C\subset\fM'$ be compact and connected with more than one point and
$\pi'_\pm(C)\subset\Gamma$. Then $\pi_\pm(C)=f^{-k_\pm}(\pi'_\pm(C))\subset\Gamma$, so by the
theorem $\pi_\pm(C)$ has more than one point and lies in the closure $\bar G_\pm$ of a gap;
hence $\pi'_\pm(C)$ has more than one point and lies in $f^{k_\pm}(\bar G_\pm)$, the closure
of a gap (Lemma~\ref{lem:wd-minimal}(e)). The same conclusion follows from (b) and the theorem
applied to $(\fM',\pi'_\pm)$.
\end{remark}

\section{Invariant rings of the return maps}\label{sec:ring}

In this section we pass from the normal forms of Part~III to maps of an annulus. Near a
saddle of the strong system of an edge, and near a family of hyperbolic periodic orbits of
the model of a node, the system on the level has an invariant surface on which the map of
one turn of the clock is an exact twist map. We describe this surface, its generating
function, the relation of the latter to the action form $\lambda=p\cdot d\theta$, the
invariant circles which bound the working annuli, and the invariant manifolds of these
annuli. Throughout the section $F\in\Sect(O,\bar a)$ and $E\in\cI$ are fixed,
$\Reg\subset\Lambda_{F,E}$ is an open set on which the Hamiltonian vector field $X$ of
$H+F$ has no zeros, and $m=n-1$.

\subsection{Reduced charts}\label{ss:ring-reduced}
All the charts of Part~III describe a piece of the level as the extended phase space of a
Hamiltonian system which is periodic in time, and they relate the action form to the
Poincar\'e--Cartan form of this system. We fix this structure.

\begin{definition}\label{def:ring-reduced}
A \emph{reduced chart} of\/ $\Reg$ of class $C^k$ consists of a manifold\/ $\mathbb V$ of
dimension $2m$ with a $1$-form $\vartheta$ whose differential is symplectic, a number
$d\in(0,1]$, the \emph{step}, and a local diffeomorphism
$\Xi:\widetilde{\mathcal V}\to\Reg$ of class $C^k$, defined on an open subset\/
$\widetilde{\mathcal V}$ of\/ $\mathbb V\times(\R/d\Z)$, such that
\begin{equation}\label{eq:ring-reduced}
 \Xi^*\lambda=c_\Xi\,\bigl(\vartheta-\mathcal K\,ds\bigr)+\beta_\Xi+dR_\Xi,\qquad
 ds\bigl(\Xi^*X\bigr)>0 ,
\end{equation}
where $s$ is the coordinate on $\R/d\Z$, $c_\Xi\ne0$ is a constant, $\mathcal K$ is a
function of class $C^2$ on\/ $\widetilde{\mathcal V}$, the time included, the
\emph{Hamiltonian} of the chart, $\beta_\Xi$ is a closed $1$-form and $R_\Xi$ a function.
For the restricted charts of Section~\ref{ss:ring-restricted} the dimension of\/ $\mathbb V$
is $2q<2m$, and\/ $\Xi$ is an injective immersion of class $C^k$ whose image is tangent to
the vector field $X$, instead of a local diffeomorphism; everything else is as above.
\end{definition}

Here $\Xi^*X$ is the vector field on\/ $\widetilde{\mathcal V}$ which $\Xi$ maps to $X$; for
an immersion it is defined because $X$ is tangent to the image.
The \emph{system of the chart} is the Hamiltonian system of\/ $\mathcal K$ with respect to
$d\vartheta$ in the time $s$; its solutions are curves $s\mapsto(\zeta(s),s)$ in\/
$\widetilde{\mathcal V}$, where $s$ is lifted to $\R$.

\begin{lemma}\label{lem:ring-reduced}
A reduced chart maps the solutions of its system to arcs of orbits of $\phi^t$, described
in the direction of the flow. If a solution is closed after the time $qd$, where $q\ge1$
is an integer, and is not closed earlier, and\/ $\Xi$ is injective on it, then its image is
a cycle $\gamma$ in $\Reg$, and
\begin{equation}\label{eq:ring-cycle-action}
 \mathcal A(\gamma)=c_\Xi\oint\bigl(\vartheta-\mathcal K\,ds\bigr)+\oint\beta_\Xi ,
\end{equation}
the integrals being taken along the solution.
\end{lemma}

\begin{proof}
The kernel of the form $d(\vartheta-\mathcal K\,ds)$ at a point of\/
$\widetilde{\mathcal V}$ is the line spanned by the vector field of the system,
$\partial_s+X_{\mathcal K}$, because $d\vartheta$ is nondegenerate on the slices. The
field $X$ spans the kernel of the restriction of $d\lambda$ to the level, and\/ $\Xi$ maps
$\widetilde{\mathcal V}$ into the level; hence $\Xi^*X$ lies in the kernel of
$\Xi^*d\lambda$, which is the form $c_\Xi\,d(\vartheta-\mathcal K\,ds)$ by
\eqref{eq:ring-reduced}. Thus
$\Xi^*X=ds(\Xi^*X)\,(\partial_s+X_{\mathcal K})$ with $ds(\Xi^*X)>0$: the solutions of the
system are mapped onto arcs of orbits, described in the direction of the flow. This holds
for a local diffeomorphism and for an immersion alike. The formula for the action is the
integral of \eqref{eq:ring-reduced}.
\end{proof}

The charts of Part~III are reduced charts. For a node chart, \eqref{eq:node-form} is
\eqref{eq:ring-reduced} with $\vartheta=J\cdot dx$, $d=\delta$, $c_\Xi=\delta$, a form
$\beta_\Xi$ with constant coefficients and $R_\Xi=-\delta^2U_*$; here\/ $\Xi$ is the
composition of the clock chart, of the solution of the equation of the level with respect
to the momentum of the clock, and of the change \eqref{eq:node-variables}. For the edge
charts and for the charts of the free turns the same follows from \eqref{eq:edge-form},
from the identities of Lemmas~\ref{lem:rescaling}--\ref{lem:frozen} and from
\eqref{eq:hyp-form}; the constants are computed where they are needed. A reduced chart
\emph{has the model $K_*$ with the error $\xi$ in $C^k$ on\/ $\mathbb M$} if\/
$\mathbb V$ is an open subset of\/ $(\R^m/\Gamma)\times\R^m$ for a lattice $\Gamma$ of
finite index in $\Z^m$, $\vartheta=J\cdot dx$, $\mathbb M\subset\mathbb V$ is open with\/
$\mathbb M\times(\R/d\Z)\subset\widetilde{\mathcal V}$, $K_*$ is a function on\/
$\mathbb M$, $\mathcal K$ is of class $C^k$ in the space variables on\/
$\mathbb M\times(\R/d\Z)$, with these derivatives continuous in all the variables, and
\[
 \sup_s\bigl\|\mathcal K(\cdot,s)-K_*\bigr\|_{C^k(\mathbb M)}\le\xi .
\]

\subsection{Twist charts}\label{ss:ring-twist}
A twist chart is a reduced chart together with an invariant surface of its system, carrying
coordinates in which the restricted system is a small perturbation of an integrable one
with a twist, and together with the strong fibres of this surface.

\begin{definition}\label{def:ring-twist}
Let $k\ge3$. A \emph{twist chart} of class $C^k$ in $\Reg$ consists of a reduced chart\/
$(\mathbb V,\vartheta,d,\Xi)$ of\/ $\Reg$ with the Hamiltonian $\mathcal K$; an open
interval\/ $\mathsf P$; a map
\[
 \imath:(\R/d\Z)\times\T\times\mathsf P\to\widetilde{\mathcal V},\qquad
 \imath(s,a,p)=\bigl(\iota_s(a,p),s\bigr),
\]
which is an embedding of class $C^1$, of class $C^k$ in $(a,p)$, such that\/
$\Xi\circ\imath$ is injective; an open set\/ $\mathcal N\subset\widetilde{\mathcal V}$, the
\emph{tube}, which contains the image $\widetilde{\mathcal G}$ of\/ $\imath$, the
\emph{graph} of the chart; a sign $\sigma=\pm1$; functions\/ $\mathsf h$ on\/ $\mathsf P$
and $g$, $\mathfrak G$ on $(\R/d\Z)\times\T\times\mathsf P$; and positive numbers\/
$\mathsf t_-\le\mathsf t_+$, $\mu_f$, $C_f$, $r_f$. The following is required. Let
$\widehat{\mathcal H}=\mathsf h(p)+g(s,a,p)$; its Hamiltonian system with respect to
$dp\wedge da$ in the time $s$ is the \emph{restricted system}.
\begin{enumerate}[label=\textup{(T\arabic*)},leftmargin=*]
\item\label{T1r} $\mathsf h$ is of class $C^{k+1}$, $\mathsf t_-\le\mathsf h''\le\mathsf t_+$,
$g$ is of class $C^k$ in $(a,p)$, the function $g$ and its derivatives with respect to
$(a,p)$ of orders at most $k$ are continuous in $(s,a,p)$, and
\[
 \imath^*\bigl(\vartheta-\mathcal K\,ds\bigr)
 =\sigma\,\bigl(p\,da-\widehat{\mathcal H}\,ds\bigr)+d\mathfrak G .
\]
\item\label{T2r} \emph{Invariance.} The map\/ $\imath$ sends the solutions of the restricted
system with values in\/ $\T\times\mathsf P$ to solutions of the system of the chart.
\item\label{T3r} \emph{Full stay.} Every solution of the system of the chart which is defined
and lies in\/ $\mathcal N$ for all $s\in\R$ is the image under\/ $\imath$ of a solution of
the restricted system.
\item\label{T4r} \emph{Fibres.} There are maps\/ $\mathsf W^s$, $\mathsf W^u$ of class $C^1$
from $(\R/d\Z)\times\T\times\mathsf P\times\{\xi\in\R^{m-1}:|\xi|<r_f\}$ to\/
$\widetilde{\mathcal V}$, with images contained in a compact subset of\/
$\widetilde{\mathcal V}$, which preserve $s$, are embeddings, and satisfy\/
$\mathsf W^s(s,a,p,0)=\mathsf W^u(s,a,p,0)=\imath(s,a,p)$, with the following properties.
Let $b(s)=\imath(s,a(s),p(s))$, $s_0\le s\le s_1$, be the image of a solution of the
restricted system, and let\/ $|\xi_0|<r_f/C_f$. Then the solution $\tilde z$ of the system
of the chart with $\tilde z(s_0)=\mathsf W^s(s_0,a(s_0),p(s_0),\xi_0)$ is defined for
$s_0\le s\le s_1$ and
\[
 \tilde z(s)=\mathsf W^s\bigl(s,a(s),p(s),\xi(s)\bigr),\qquad
 |\xi(s)|\le C_f\,|\xi_0|\,e^{-\mu_f(s-s_0)} ;
\]
the derivatives of the difference $\tilde z(s)-b(s)$ with respect to the initial data
$a(s_0)$, $p(s_0)$, $\xi_0$ are bounded by $C_f\,e^{-\frac34\mu_f(s-s_0)}$, and those of
$b(s)$ by $C_f\,e^{\frac18\mu_f(s-s_0)}$.
Conversely, if a solution $\tilde z(s)$, $s\ge s_0$, of the system of the chart lies in\/
$\mathcal N$ and\/ $|\tilde z(s)-b(s)|\le Ce^{-\frac12\mu_f(s-s_0)}$ for the image $b$ of a
solution of the restricted system defined for $s\ge s_0$, then $\tilde z(s)$ lies in the
image of\/ $\mathsf W^s(s,a(s),p(s),\cdot)$ for all large $s$, and $b$ is the only such
solution. The same holds for\/ $\mathsf W^u$ with the direction of the time reversed.
\end{enumerate}
\end{definition}

The sign $\sigma$ is needed because the variational theory of Section~\ref{sec:twist}
requires a positive twist: if the Hamiltonian of the kept pair has a negative second
derivative, the momentum is replaced by the opposite one, and the action form of the
surface changes sign. The sets\/ $\mathsf W^s(s,a,p,\cdot)$ and\/
$\mathsf W^u(s,a,p,\cdot)$ are the \emph{strong stable} and \emph{strong unstable fibres} of
the point\/ $\imath(s,a,p)$, which is their \emph{base}. The unions of the fibres are
submanifolds of class $C^1$ and of dimension $m+2$ of\/ $\widetilde{\mathcal V}$, which is
of dimension $2m+1$; we denote them by $W^s_{\mathrm{loc}}$ and $W^u_{\mathrm{loc}}$.

Twist charts are obtained from the following normal form.

\begin{proposition}[from the normal form to a twist chart]\label{prop:ring-normal}
Let $r\ge2$, $C_0\ge1$, $\rho_1>0$, $0<\mathsf t_-\le\mathsf t_+$, let $L_0$ be a hyperbolic
Hamiltonian operator on $\R^{2(m-1)}$, and let\/
$\mathsf P_1\Subset\mathsf P_0$ be open intervals. There are positive numbers $\xi_0$,
$\rho$, $C$, $\mu_f$, $C_f$, $r_f$, depending only on these data, with the following
property. Let\/ $(\mathbb V,\vartheta,d,\Xi)$ be a reduced chart of\/ $\Reg$ such that
\[
 \mathbb V\supset\T\times\mathsf P_0\times\{\zeta\in\R^{2(m-1)}:|\zeta|<3\rho_1\},\qquad
 \vartheta=J\,dY+P\cdot dx,\quad\zeta=(x,P),
\]
$\widetilde{\mathcal V}$ contains the product of this set with $\R/d\Z$, and
\[
 \mathcal K=\mathsf h_0(J)+N(s,Y,J,\zeta)+G(s,Y,J,\zeta),
\]
where\/ $\mathsf h_0$, $N$, $G$ satisfy \ref{P1}--\ref{P3} for $J\in\mathsf P_0$, with
$q=1$, $q'=m-1$ and with \ref{P2} in the form of Remark~\ref{rem:hyp}\ref{rem:hyp-N}, with
$\epsilon_1\le\epsilon_1^0$ and $\epsilon_2\le\xi_0$, and where
$\mathsf t_-\le\sigma\,\mathsf h_0''\le\mathsf t_+$ for a sign $\sigma$. Then there are
objects which satisfy all the requirements of a twist chart of class $C^{r+1}$ in $\Reg$
with this reduced chart and this sign, except possibly the injectivity of\/
$\Xi\circ\imath$; if\/ $\Xi$ is injective on the product above, then\/ $\Xi\circ\imath$ is
injective and these objects form a twist chart. Here\/
$\mathsf P=\sigma\mathsf P_1$,
\[
 \mathsf h(p)=\sigma\,\mathsf h_0(\sigma p),\qquad
 \sup_s\|g(s,\cdot)\|_{C^{r+1}}\le C\epsilon_2,\qquad
 \sup_s\bigl\|\iota_s(a,p)-(a,\sigma p,0)\bigr\|_{C^{r+1}}\le C\epsilon_2 ,
\]
the tube\/ $\mathcal N$ is an open set with
\[
 \{J\in\mathsf P_1^\flat,\ |\zeta|<\rho\}\times(\R/d\Z)\ \subset\ \mathcal N\ \subset\
 \{J\in\mathsf P_1',\ |\zeta|<\rho\}\times(\R/d\Z),
\]
where\/ $\mathsf P_1^\flat$ is the set of the points of\/ $\mathsf P_1$ whose distance from
its ends is greater than $C\epsilon_2^2$ and\/ $\mathsf P_1'$ is the neighbourhood of\/
$\mathsf P_1$ of half the distance to the complement of\/ $\mathsf P_0$, and the numbers of
the fibres are $\mu_f$, $C_f$, $r_f$. At every fixed time $s$ the maps\/
$\mathsf W^s(s,\cdot)$, $\mathsf W^u(s,\cdot)$ differ by at most $C\epsilon_2$ in $C^1$,
with respect to $(a,p,\xi)$, from the corresponding maps of the system with $G=0$, whose
graph is $\{\zeta=0\}$. The number\/ $\mathsf t_-$ enters only the inequality of
\ref{T1r}: the numbers
$\xi_0$, $\rho$, $C$, $\mu_f$, $C_f$, $r_f$ and the objects constructed do not depend on
it.
\end{proposition}

\begin{proof}
We extend\/ $\mathsf h_0$ from\/ $\mathsf P_1'$ to $\R$ with bounds for the
derivatives of orders two to $r+6$ which depend only on $C_0$, $r$ and the intervals\/
$\mathsf P_1\Subset\mathsf P_0$ \textup{(}the lower bound of the twist is not required
of the extension and is not used below\textup{)}, multiply $G$ and $N-N_2$, where $N_2$ is the quadratic
part of $N$ at $\zeta=0$, by a cut-off function of $J$ which is equal to one on\/
$\mathsf P_1'$ and has compact support in\/ $\mathsf P_0$, and replace $J$ in the coefficients
of $N_2$ by a smooth function of $J$ which is the identity on\/ $\mathsf P_1'$ and has
values in\/ $\mathsf P_0$. This is the extension of Remark~\ref{rem:hyp}(2). Theorem
\ref{thm:hyp} and Remark~\ref{rem:hyp} apply to the extended Hamiltonian, with constants
which depend on the data only. We obtain the function\/ $\mathsf Z$, the canonization
$\Psi_s$ and the Hamiltonian \eqref{eq:hyp-restricted}. Let
$\hat w=(\hat Y,\hat J)$ be the coordinates on the graph and put $a=\hat Y$,
$p=\sigma\hat J$,
\begin{gather*}
 \iota_s(a,p)=\bigl(\Psi_s(a,\sigma p),\ \mathsf Z(s,\Psi_s(a,\sigma p))\bigr),\\
 g(s,a,p)=\sigma\,\bigl(G(s,\hat w,0)+G_2(s,\hat w)\bigr),\qquad\hat w=(a,\sigma p).
\end{gather*}
Then \ref{T1r} is \eqref{eq:hyp-form}, since
$\hat J\,d\hat Y-\widehat{\mathcal H}_0\,ds=\sigma(p\,da-\sigma\widehat{\mathcal H}_0\,ds)$
for the Hamiltonian $\widehat{\mathcal H}_0$ of \eqref{eq:hyp-restricted}, and the bounds
are those of Theorem~\ref{thm:hyp}; the restricted Hamiltonian is of class $C^{r+1}$ and
the graph of class $C^{r+1}$ in the new coordinates, and\/ $\imath$ is of class $C^1$ in
all the variables by Theorem~\ref{thm:hyp}. The derivatives of $g$ with respect to $(a,p)$
of orders at most $r+1$ are continuous in $(s,a,p)$: by \ref{P3} this holds for the
derivatives of $G$, by Theorem~\ref{thm:graph}(c) and \eqref{eq:hyp-invariance} for the
derivatives of\/ $\mathsf Z$ and of\/ $\partial_s\mathsf Z$ with respect to $w$, and the
fields\/ $\mathsf X_\tau$, their flows and the functions $b_\tau$ of Step~4 of the proof of
Theorem~\ref{thm:hyp} are obtained from these functions by operations which preserve this
property. The tube\/ $\mathcal N$ is the set of the
points $(w,\zeta,s)$ with\/ $|\zeta|<\rho$ for which the second component of\/
$\Psi_s^{-1}(w)$ lies in\/ $\mathsf P_1$. It is open and contains the graph, and the
inclusions of the statement follow from $\|\Psi_s-\id\|\le C\epsilon_2^2$. On the set where
$J\in\mathsf P_1'$ and\/ $|\zeta|<\rho$ the extended system coincides with the system of
the chart. This gives \ref{T2r} for the solutions with $\sigma p\in\mathsf P_1$, and
\ref{T3r}: a solution which stays in the tube is a solution of the extended system with\/
$|\zeta|\le\rho$, so it lies on the graph of\/ $\mathsf Z$, and by the definition of the
tube its coordinates on the graph satisfy $\sigma p\in\mathsf P_1$. The fibres are those of
Theorem~\ref{thm:fibres} for the system \eqref{eq:hyp-cut}, restricted to the bases with
$\sigma p\in\mathsf P_1$ and to a ball of a radius $r_f$ so small that the fibres and the
solutions of the first part of \ref{T4r} stay in the set where $J\in\mathsf P_1'$ and\/
$|\zeta|<\rho$; they are of class $C^1$ in all the variables by
Theorem~\ref{thm:fibres}(d), and they lie in the compact set where $J$ belongs to the
closure of\/ $\mathsf P_1'$ and\/ $|\zeta|\le\rho$. We take $\mu_f=\mu_1=\mu/2$, where
$\mu$ is the exponent of \ref{N1} for $L_0$ in Step~2 of the proof of
Theorem~\ref{thm:hyp}. By
Theorem~\ref{thm:fibres}(b) with $j=1$ the derivatives of the difference decay with the
exponent $\mu_1-\mu_0$ and those of the base grow with the exponent at most $\mu_0$, where
$\mu_0=\mu/(4(k+3))\le\mu_1/8$ with the number $k=r+3$ of Step~2 of the proof of
Theorem~\ref{thm:hyp}. The converse statement is Theorem~\ref{thm:fibres}(c). In
the system \eqref{eq:hyp-cut} the perturbation enters through the parameter $e$, which is
one of the central variables; by Theorem~\ref{thm:fibres}(b), at a fixed time, the fibres
are of class $C^2$ in the central variables and in $\xi$, with derivatives bounded for
$|\xi|\le r_f$, so their $C^1$ distance from the fibres for $e=0$, with respect to the base
point and $\xi$, is at most $C|e|\le C\epsilon_2$. The bases are parametrized by $(a,p)$
through $\Psi_s$, and $\|\Psi_s-\id\|_{C^{r+1}}\le C\epsilon_2^2$; this gives the
$C^1$ closeness of the maps $\mathsf W^s(s,\cdot)$, $\mathsf W^u(s,\cdot)$ at every fixed
time. Their derivatives with respect to $s$ are not controlled uniformly: by
\eqref{eq:hyp-Z} only the derivative of\/ $\mathsf Z$ along the free motion is small. If\/
$\Xi$ is injective, so is\/ $\Xi\circ\imath$.
\end{proof}

For an edge chart the hypotheses of the proposition are those of
Proposition~\ref{prop:edge-graph}, which is thus completed by the fibres and by the identity
\ref{T1r}. The case of a family of periodic orbits requires a preparation.

\subsection{A family of periodic orbits}\label{ss:ring-family}
Let\/ $\mathbb M_0$ be an open subset of\/ $(\R^m/\Gamma)\times\R^m$ with the form
$\vartheta=J\cdot dx$, and let $K_*$ be a real-analytic function on\/ $\mathbb M_0$, with
the flow $\Phi_*^t$; in this subsection the coordinates of\/ $\mathbb M_0$ are not used
otherwise, and the letters $Y$, $J$, $x$, $P$ denote the coordinates of
Lemma~\ref{lem:ring-floquet}. We use the terms of Section~\ref{ss:active-model}. Let
$\gamma(\mathcal E)$, $\mathcal E\in\mathsf I$, be a family of simple cycles of $K_*$,
depending analytically on the level $\mathcal E$ in an open interval\/ $\mathsf I$, each
of them hyperbolic in its level, with the period $\mathcal T(\mathcal E)$. The union
$\mathcal C$ of these cycles is an analytic surface, the \emph{cylinder} of the family.

\begin{lemma}[coordinates near a family of cycles]\label{lem:ring-floquet}
For every $\mathcal E_0\in\mathsf I$ there are an open interval\/ $\mathsf P_0$,
a number $\rho_1>0$ and an analytic map
\[
 \Phi:(\R/2\Z)\times\mathsf P_0\times\{\zeta\in\R^{2(m-1)}:|\zeta|<3\rho_1\}\to\mathbb M_0,
\]
which is a local diffeomorphism, with the following properties.
\begin{enumerate}[label=\textup{(\alph*)},leftmargin=*]
\item $\Phi^*\vartheta=J\,dY+P\cdot dx+dR_0$ with an analytic function $R_0$ on the domain
of\/ $\Phi$, where $\zeta=(x,P)$; for a point\/ $\Phi(Y,J,0)$ of the cylinder the number
$J$ is the integral of $\vartheta$ over the cycle through this point.
\item $K_*\circ\Phi=\mathsf h_0(J)+N(Y,J,\zeta)$, where $N(Y,J,0)=0$,
$\partial_\zeta N(Y,J,0)=0$, and the matrix $\partial^2_\zeta N(Y,J,0)=A(J)$ does not
depend on $Y$; the operator\/ $\mathbb JA(J)$ is hyperbolic.
\item $\Phi(Y,J,0)\in\gamma(\mathsf h_0(J))$, the function\/ $\mathsf h_0$ is a
diffeomorphism of\/ $\mathsf P_0$ onto a neighbourhood of $\mathcal E_0$, and
\[
 \mathsf h_0'(J)=\frac1{\mathcal T},\qquad
 \mathsf h_0''(J)=-\frac{\mathcal T'}{\mathcal T^3},\qquad
 \text{evaluated at }\mathcal E=\mathsf h_0(J).
\]
\item There is a diagonal matrix of signs\/ $\mathsf D$ on\/ $\R^{2(m-1)}$ which multiplies
$x_i$ and $P_i$ by the same sign for every $i$, so that it is an orthogonal symplectic
involution preserving the form $P\cdot dx$, which commutes with all the operators\/
$\mathbb JA(J)$ and satisfies
$\Phi(Y+1,J,\zeta)=\Phi(Y,J,\mathsf D\zeta)$, $R_0(Y+1,J,\zeta)=R_0(Y,J,\mathsf D\zeta)$;
the map\/ $\Phi$ is injective on every set
$\{Y_0\le Y<Y_0+1\}$, and its image is a neighbourhood of the part of the cylinder over\/
$\mathsf h_0(\mathsf P_0)$. Moreover $\mathsf D=1$ if and only if no multiplier of the cycle
$\gamma(\mathcal E_0)$ is a negative real number; in this case\/ $\Phi$ and $R_0$ have the
period one in $Y$, and\/ $\Phi$ is injective on $(\R/\Z)\times\mathsf P_0\times
\{|\zeta|<3\rho_1\}$.
\end{enumerate}
\end{lemma}

\begin{proof}
\emph{The cylinder.} Let $z_0(\mathcal E)\in\gamma(\mathcal E)$ be an analytic curve, and
$\varphi(Y,\mathcal E)=\Phi_*^{Y\mathcal T(\mathcal E)}(z_0(\mathcal E))$. This is an analytic
parametrization of the cylinder, of period one in $Y$, with
$\partial_Y\varphi=\mathcal T\,X_{K_*}$. For the symplectic form $\omega=d\vartheta$ we have
$\omega(v,X_{K_*})=dK_*(v)$, and $K_*\circ\varphi=\mathcal E$; hence
$\varphi^*\omega=\mathcal T(\mathcal E)\,d\mathcal E\wedge dY$. Let
$J(\mathcal E)=\oint_{\gamma(\mathcal E)}\vartheta$. By Stokes' formula for
$\varphi^*\vartheta$ on the part of the cylinder between two levels,
$J(\mathcal E_2)-J(\mathcal E_1)=\int_{\mathcal E_1}^{\mathcal E_2}\mathcal T\,d\mathcal E$,
so $J$ is a primitive of\/ $\mathcal T$; let\/ $\mathsf h_0$ be the inverse function. Then
$\varphi^*\omega=dJ\wedge dY$, the cylinder is a symplectic surface, and (c) holds for
$\Phi(Y,J,0)=\varphi(Y,\mathsf h_0(J))$.

\emph{The normal bundle.} For $z\in\mathcal C$ let\/ $\mathfrak N_z$ be the
$\omega$-orthogonal complement of $T_z\mathcal C$; it is a symplectic subspace of
dimension $2(m-1)$, complementary to $T_z\mathcal C$, and these subspaces are invariant
under the derivative of the flow. Since $X_{K_*}$ is tangent to the cylinder, $dK_*$
vanishes on\/ $\mathfrak N_z$, so the tangent space of the level at $z$ is the sum of\/
$\mathfrak N_z$ and of the line of the field, and the multipliers of the cycle in its level
are the eigenvalues of the \emph{monodromy} $M(\mathcal E)$, the restriction of
$D\Phi_*^{\mathcal T}(z_0)$ to\/ $\mathfrak N_{z_0}$. We choose a symplectic basis of\/
$\mathfrak N_{z_0(\mathcal E)}$ depending analytically on $\mathcal E$ near
$\mathcal E_0$; then $M(\mathcal E)$ is an analytic family of symplectic matrices without
eigenvalues on the unit circle.

\emph{The logarithm.} Let $\mathsf l$ be the following holomorphic function on a
neighbourhood of the spectrum of $M(\mathcal E_0)$: near a real eigenvalue,
$\mathsf l(\lambda)=\mathrm{Log}(\lambda^2)$ with the principal branch; near an eigenvalue
in the open upper half-plane, $\mathsf l(\lambda)=2\ln|\lambda|+2i\arg\lambda$ with
$\arg\lambda\in(0,\pi)$; near an eigenvalue in the lower half-plane, the same with
$\arg\lambda\in(-\pi,0)$. Then $e^{\mathsf l(\lambda)}=\lambda^2$,
$\mathsf l(\bar\lambda)=\overline{\mathsf l(\lambda)}$ and
$\mathsf l(1/\lambda)=-\mathsf l(\lambda)$. For $\mathcal E$ close to $\mathcal E_0$ let
\[
 B(\mathcal E)=\frac{1}{2\mathcal T(\mathcal E)}\,\mathsf l\bigl(M(\mathcal E)\bigr),
\]
defined by the Riesz integral. It is a real matrix, analytic in $\mathcal E$, commuting
with $M$, and $e^{2\mathcal TB}=M^2$. Since $M^{-1}=\mathbb J^{-1}M^t\,\mathbb J$ and\/
$\mathsf l(1/\lambda)=-\mathsf l(\lambda)$, we get
$\mathbb J^{-1}B^t\,\mathbb J=-B$, that is, $B=\mathbb JA$ with a symmetric matrix $A$.
The real parts of the eigenvalues of $B$ are the numbers $\ln|\lambda|/\mathcal T\ne0$, so
$B$ is hyperbolic. The matrix\/ $\mathsf D=Me^{-\mathcal TB}$ is symplectic, commutes with
$B$, and\/ $\mathsf D^2=1$. More precisely, $\mathcal TB=\frac12\mathsf l(M)$, so on the
spectral subspace of $M(\mathcal E)$ which belongs to the eigenvalues close to an eigenvalue
$\lambda_0$ of $M(\mathcal E_0)$ the matrix\/ $\mathsf D$ is the value at $M$ of the
holomorphic function $\lambda e^{-\mathsf l(\lambda)/2}$. Near a non-real $\lambda_0$ and near
a positive $\lambda_0$ we have $e^{\mathsf l(\lambda)/2}=\lambda$, and near a negative
$\lambda_0$ we have $e^{\mathsf l(\lambda)/2}=-\lambda$; so\/ $\mathsf D=-1$ on the spectral
subspace of the eigenvalues close to the negative eigenvalues of $M(\mathcal E_0)$ and\/
$\mathsf D=1$ on its complement. In particular\/ $\mathsf D=1$ if and only if
$M(\mathcal E_0)$ has no negative real eigenvalue. An involution which is symplectic splits
the space into the
$\omega$-orthogonal sum of its two eigenspaces; choosing symplectic bases in them,
analytic in $\mathcal E$, we may assume that\/ $\mathsf D$ is a diagonal matrix of signs,
the same for all $\mathcal E$, which multiplies the two coordinates $x_i$, $P_i$ of each
pair by the same sign; such a matrix preserves the form $P\cdot dx$.

\emph{The frame.} Let $Q(Y,\mathcal E)$ be the matrix whose columns are the images of the
vectors of the chosen basis under
$D\Phi_*^{Y\mathcal T}(z_0)\,e^{-Y\mathcal TB}$; they form a symplectic basis of\/
$\mathfrak N_{\varphi(Y,\mathcal E)}$, and
\[
 Q(Y+1,\mathcal E)=Q(Y,\mathcal E)\,\mathsf D,\qquad Q(Y+2,\mathcal E)=Q(Y,\mathcal E),
\]
because $D\Phi_*^{\mathcal T}(z_0)$ acts on\/ $\mathfrak N_{z_0}$ as $M$ and $M$ commutes
with $B$. In this frame the derivative of the flow along a cycle acts on the normal
vectors as $e^{tB}$. Let
\[
 \Phi_0(Y,J,\zeta)=\varphi\bigl(Y,\mathsf h_0(J)\bigr)+Q\bigl(Y,\mathsf h_0(J)\bigr)\zeta ,
\]
where the sum is taken in a local lift of\/ $\mathbb M_0$ to $\R^{2m}$. It is a local
diffeomorphism near $\zeta=0$, $\Phi_0(Y+1,J,\zeta)=\Phi_0(Y,J,\mathsf D\zeta)$, and the
form $\omega_1=\Phi_0^*\omega$ coincides with $\omega_0=dJ\wedge dY+dP\wedge dx$ at the
points with $\zeta=0$.

\emph{The symplectic correction.} Let $\alpha$ be the $1$-form obtained from
$\omega_1-\omega_0$ by the homotopy operator of the contraction $\zeta\mapsto t\zeta$;
then $d\alpha=\omega_1-\omega_0$ and the coefficients of $\alpha$ vanish to the second
order at $\zeta=0$. The vector fields $v_t$ defined by
$\iota_{v_t}(\omega_0+t(\omega_1-\omega_0))=-\alpha$ vanish to the second order at
$\zeta=0$, and the time-one map\/ $\Psi$ of their flow is defined for small\/ $|\zeta|$,
satisfies $\Psi^*\omega_1=\omega_0$ and differs from the identity by terms of the second
order in $\zeta$. All these objects are invariant under the transformation
$(Y,\zeta)\mapsto(Y+1,\mathsf D^{-1}\zeta)$, which preserves $\omega_0$, $\omega_1$ and
commutes with the contraction. We put $\Phi=\Phi_0\circ\Psi$, with $\rho_1$ small and\/
$\mathsf P_0$ a small interval. Then $\Phi^*\omega=\omega_0$, so the form
$\Phi^*\vartheta-J\,dY-P\cdot dx$ is closed. The first cohomology of the domain is
generated by $dY$, and the integral of this form over the circle $\zeta=0$,
$J=\mathrm{const}$, $0\le Y\le2$, which covers the cycle twice, is
$2\oint_\gamma\vartheta-2J=0$; hence the form is exact, which is (a). The transformation
$\tau(Y,J,\zeta)=(Y+1,J,\mathsf D\zeta)$ satisfies\/ $\Phi\circ\tau=\Phi$ and preserves
$J\,dY+P\cdot dx$, so $R_0\circ\tau-R_0$ is a constant $c$, and $2c=0$ because $\tau^2$ is
the identity of the domain. The rest of (d) holds by construction and by the description
of\/ $\mathsf D$ given above, the multipliers of $\gamma(\mathcal E_0)$ being the
eigenvalues of $M(\mathcal E_0)$; the injectivity for small $\rho_1$ follows from the fact
that the cycles are simple and the family is embedded.

\emph{The Hamiltonian.} The function $K_*\circ\Phi$ is equal to\/ $\mathsf h_0(J)$ for
$\zeta=0$, and its derivative with respect to $\zeta$ vanishes there, because $dK_*$
vanishes on the normal spaces. Let $A(Y,J)$ be its second derivative at $\zeta=0$. The
flow of $K_*\circ\Phi$ with respect to $\omega_0$ is conjugate by\/ $\Phi$ to
$\Phi_*^t$. Its linearization along a solution with $\zeta=0$ is
$\delta\dot\zeta=\mathbb JA(Y,J)\,\delta\zeta$, $\delta\dot J=0$,
$\delta\dot Y=\mathsf h_0''\,\delta J$, since the mixed derivatives
$\partial_\zeta\partial_JN$ and $\partial_\zeta\partial_YN$ vanish at $\zeta=0$. On the
other hand, the derivative of\/ $\Phi$ at $\zeta=0$ in the direction of $\zeta$ is the
frame $Q$, in which the linearized flow is generated by the constant matrix $B$, in the
time $t=Y\mathcal T$ of the flow. Hence\/ $\mathbb JA(Y,J)=B$ does not depend on $Y$.
\end{proof}

\begin{proposition}[twist charts near a family of cycles]\label{prop:ring-family}
Let the family $\gamma(\mathcal E)$ be analytic on a neighbourhood of a compact interval\/
$[\mathcal E_1,\mathcal E_2]\subset\mathsf I$, let it have a twist:
$\mathcal T'\ne0$, and let no cycle $\gamma(\mathcal E)$,
$\mathcal E_1\le\mathcal E\le\mathcal E_2$, have a multiplier which is a negative real
number. Let $r\ge2$. There are a finite covering of\/
$[\mathcal E_1,\mathcal E_2]$ by open intervals\/ $\mathsf I_j$, neighbourhoods\/
$\mathbb M_j$ of the parts of the cylinder over the closures of\/ $\mathsf I_j$, and
positive numbers $\xi_0$, $C$, $\rho_*$, $\mathsf t_\pm$, $\mu_f$, $C_f$, $r_f$, depending
only on $K_*$, on the family and on $r$, with the following property. Let\/
$(\mathbb V,\vartheta,d,\Xi)$ be a reduced chart of\/ $\Reg$ of class $C^{r+6}$, injective,
which has the model $K_*$ with an error $\xi\le\xi_0$ in $C^{r+6}$ on\/ $\mathbb M_j$. Then
there is a twist chart of class $C^{r+1}$ in $\Reg$ with the reduced chart\/
$(\mathbb V,\vartheta,d,\Xi)$, with the sign $\sigma=-\sign\mathcal T'$, and with the
following properties.
\begin{enumerate}[label=\textup{(\alph*)},leftmargin=*]
\item There are an interval\/ $\mathsf P$ and an analytic parametrization
$\varphi_j(a,p)$, $(a,p)\in\T\times\mathsf P$, of the part of the cylinder over the
interval $\sigma\mathsf h(\mathsf P)$, which contains the closure of\/ $\mathsf I_j$, with
$\varphi_j(a,p)\in\gamma(\sigma\mathsf h(p))$ and
$\varphi_j^*\vartheta=\sigma\,p\,da+dR$, so that $\sigma p$ is the integral of $\vartheta$
over the cycle, such that
\[
 \mathsf h'(p)=\frac{1}{\mathcal T},\qquad
 \mathsf h''(p)=\frac{|\mathcal T'|}{\mathcal T^3}\in[\mathsf t_-,\mathsf t_+]
 \qquad\text{at }\mathcal E=\sigma\mathsf h(p),
\]
and
$\sup_s\|\iota_s-\varphi_j\|_{C^{r+1}}\le C\xi$, $\sup_s\|g(s,\cdot)\|_{C^{r+1}}\le C\xi$.
\item The tube\/ $\mathcal N$ contains the product with $\R/d\Z$ of the
$\rho_*$-neighbourhood of the part of the cylinder over\/ $\mathsf I_j$, and the constants
of the fibres are $\mu_f$, $C_f$, $r_f$. At every fixed time $s$ the maps\/
$\mathsf W^s(s,\cdot)$, $\mathsf W^u(s,\cdot)$ differ by at most $C\xi$ in $C^1$, with
respect to $(a,p)$ and to the fibre coordinate, from the maps obtained by the same
construction for the error zero, that is, for the Hamiltonian $K_*$; the latter do not
depend on $s$, and the fibres which they define at a point of the cylinder are pieces of
the strong stable and strong unstable manifolds of this point with respect to the flow
of $K_*$.
\end{enumerate}
All this holds for every step $d\in(0,1]$.
\end{proposition}

\begin{proof}
For $\mathcal E_0\in[\mathcal E_1,\mathcal E_2]$ let\/ $\Phi$ be the map of
Lemma~\ref{lem:ring-floquet}. No multiplier of $\gamma(\mathcal E_0)$ is a negative real
number, so\/ $\mathsf D=1$ by (d) of the lemma: $\Phi$ and $R_0$ have the period one in
$Y$, and\/ $\Phi$ is injective on\/
$\mathbb V'=\T\times\mathsf P_0\times\{|\zeta|<3\rho_1\}$. Decreasing\/ $\mathsf P_0$ and
$\rho_1$, we may assume that\/ $\Phi$, $R_0$, $\mathsf h_0$ and $N$ are analytic on a
neighbourhood of the closure of\/ $\mathbb V'$. The sets\/ $\mathbb M_j$ of the statement
are sets\/ $\Phi(\mathbb V')$ \textup{(}see the end of the proof\textup{)}; so let the
reduced chart have the model $K_*$ on the open set\/ $\Phi(\mathbb V')$, which is a
neighbourhood of the part of the cylinder over\/ $\mathsf h_0(\mathsf P_0)$. The map\/
$\Xi'=\Xi\circ(\Phi\times\id)$ on\/
$\mathbb V'\times(\R/d\Z)$, with the form $\vartheta'=J\,dY+P\cdot dx$, is a reduced chart
of class $C^{r+6}$: it is a local diffeomorphism; by (a) of the lemma it satisfies
\eqref{eq:ring-reduced} with the same constant $c_\Xi$, the closed form
$(\Phi\times\id)^*\beta_\Xi$ and the function $R_\Xi\circ(\Phi\times\id)+c_\Xi R_0$; the
inequality in \eqref{eq:ring-reduced} holds because\/ $\Phi\times\id$ preserves $s$. It is
injective, because\/ $\Xi$ and\/ $\Phi$ are. Its Hamiltonian is
\[
 \mathcal K\circ\Phi=\mathsf h_0(J)+N(Y,J,\zeta)+G,\qquad G=(\mathcal K-K_*)\circ\Phi,\qquad
 \sup_s\|G\|_{C^{r+6}}\le C\xi ,
\]
and $G$ is of class $C^{r+6}$ in the space variables, with derivatives continuous in all
the variables. Hence the hypotheses of Proposition~\ref{prop:ring-normal} hold for this
reduced chart, with $L_0=\mathbb JA(J_0)$, $\mathsf h_0(J_0)=\mathcal E_0$, with \ref{P2} in
the form of Remark~\ref{rem:hyp}\ref{rem:hyp-N}, on a sufficiently small interval\/
$\mathsf P_0$, on which\/ $\|\mathbb JA(J)-L_0\|\le\epsilon_1^0$ \textup{(}this number
depends only on $r$ and $L_0$, so the choice of the interval does not affect it\textup{)},
with the sign $\sigma=-\sign\mathcal T'$, for which
$\sigma\mathsf h_0''=|\mathcal T'|/\mathcal T^3$, and for small $\xi_0$. Since\/ $\Xi'$ is
injective, the proposition gives a twist chart on\/ $(\mathbb V',\vartheta',d,\Xi')$, with
objects\/ $\imath_\Phi$, $\mathcal N_\Phi$, $\mathsf W^s_\Phi$, $\mathsf W^u_\Phi$
parametrized by\/ $\T\times\mathsf P$, $a=Y$, $p=\sigma J$, $\mathsf P=\sigma\mathsf P_1$,
and with functions\/ $\mathsf h(p)=\sigma\mathsf h_0(\sigma p)$, $g$, $\mathfrak G_\Phi$.
The twist chart on $(\mathbb V,\vartheta,d,\Xi)$ consists of their images under\/
$\Phi\times\id$:
\[
 \imath=(\Phi\times\id)\circ\imath_\Phi,\qquad\mathcal N=(\Phi\times\id)(\mathcal N_\Phi),
 \qquad\mathsf W^{s,u}=(\Phi\times\id)\circ\mathsf W^{s,u}_\Phi,\qquad
 \mathfrak G=\mathfrak G_\Phi+R_0\circ\imath_\Phi ,
\]
with the same $\mathsf P$, $\sigma$, $\mathsf h$ and $g$. Indeed, \ref{T1r} follows from
$(\Phi\times\id)^*(\vartheta-\mathcal K\,ds)=\vartheta'-(\mathcal K\circ\Phi)\,ds+dR_0$
\textup{(}Lemma~\ref{lem:ring-floquet}(a)\textup{)}. The map\/ $\Phi\times\id$ is a
diffeomorphism of\/ $\mathbb V'\times(\R/d\Z)$ onto an open set, it sends the solutions of
the system of\/ $\mathcal K\circ\Phi$ to the solutions of the system of the chart, and it
maps\/ $\mathcal N_\Phi$ onto\/ $\mathcal N$; this gives \ref{T2r} and \ref{T3r}. In
\ref{T4r} the maps\/ $\mathsf W^{s,u}$ are embeddings with images in a compact set, the
fibre coordinate and the estimate of\/ $|\xi(s)|$ are unchanged, and the estimates of the
derivatives are transferred from the coordinates of the lemma to those of\/ $\mathbb V$
with a larger constant $C_f$, because\/ $\Phi$ is analytic on a neighbourhood of the
closure of the set which is used: for the derivatives of the difference of a solution
$\tilde z$ on a fibre and of its base $b$ we write
$\partial(\Phi(\tilde z)-\Phi(b))=D\Phi(\tilde z)\,\partial(\tilde z-b)
+(D\Phi(\tilde z)-D\Phi(b))\,\partial b$, and after the time $\theta$ the last term is
bounded by $Ce^{-\mu_f\theta}e^{\frac18\mu_f\theta}$. The converse part of \ref{T4r} is
transferred in the same way: a solution in\/ $\mathcal N$ is the image of a solution in\/
$\mathcal N_\Phi$, and near the closure of the graph the distances in the two coordinate
systems are comparable. The map\/ $\Xi\circ\imath=\Xi'\circ\imath_\Phi$ is injective.
Finally $\varphi_j(a,p)=\Phi(a,\sigma p,0)$, and the formulas of (a) follow from
Lemma~\ref{lem:ring-floquet}(a), (c) and from the bounds of
Proposition~\ref{prop:ring-normal}; the $C^1$ closeness of the fibres in (b) follows in the
same way from the corresponding assertion of Proposition~\ref{prop:ring-normal}. For $G=0$
the graph is $\{\zeta=0\}$, the system does not depend on $s$, and the fibres consist of
the points whose solutions approach those of the base exponentially, which gives the last
assertion of (b). The intervals\/ $\mathsf I_j$ are the images under\/ $\mathsf h_0$ of
intervals with compact closures in the intervals\/ $\mathsf P_1$, for finitely many points
$\mathcal E_0$, and\/ $\mathbb M_j$ is the corresponding set\/ $\Phi(\mathbb V')$; for small
$\xi_0$ these intervals lie in the sets\/ $\mathsf P_1^\flat$ of
Proposition~\ref{prop:ring-normal}, and\/ $\Phi$ is an open map, which gives the first
assertion of (b). The constants are the worst ones.
\end{proof}

By \ref{T3r} the graphs of two twist charts of the proposition have the same invariant
subsets over the intersection of their tubes: an invariant set whose solutions stay in
both tubes lies on both graphs. The graphs themselves need not coincide.

\subsection{The map of one turn and its generating function}\label{ss:ring-step}
Let a twist chart be given. The \emph{step} of the chart is the map $f$ of the annulus
$\T\times\mathsf P$ defined by the solutions of the restricted system from $s=0$ to
$s=d$, where it is defined; by \ref{T2r} and Lemma~\ref{lem:ring-reduced} it corresponds to
the map of the first return of the orbits of $\phi^t$ on the graph to the section $s=0$.
We denote by $f$ also its lift to $\R\times\mathsf P$ which is close to the map
$(a,p)\mapsto(a+d\,\mathsf h'(p),p)$.

\begin{lemma}[the generating function]\label{lem:ring-gf}
Let\/ $\mathsf t_\pm$, $C_{\mathsf h}$ and intervals\/
$\mathsf P''\Subset\mathsf P'\Subset\mathsf P$ be given. There are $\epsilon_g^0>0$ and
$C$, depending only on these numbers and on the distances between the ends of the
intervals, with the following property. Let\/ $\mathsf h$ and $g$ be as in \ref{T1r} with
$k\ge3$, $\|\mathsf h'''\|\le C_{\mathsf h}$ and
$\epsilon_g=\sup_s\|g(s,\cdot)\|_{C^3}\le\epsilon_g^0$, let $p_0\in\mathsf P''$ and
$\Omega=d\,\mathsf h'(p_0)$. Then:
\begin{enumerate}[label=\textup{(\alph*)},leftmargin=*]
\item the step $f$ is defined on\/ $\R\times\mathsf P'$, and for $(a',p')=f(a,p)$
\[
 \Bigl|\frac{a'-a}{d}-\mathsf h'(p)\Bigr|\le C\epsilon_g,\qquad|p'-p|\le C\,d\,\epsilon_g ;
\]
\item there is a step function in the sense of Section~\ref{ss:tw-step}, with the constant
$C_L=0$,
\[
 L(x,y)=d\,\bigl[\ell(v)+\mathsf r(x,v)\bigr],\qquad v=\frac{y-x-\Omega}{d},
\]
with the twist bounds $1/\mathsf t_+\le\ell''\le1/\mathsf t_-$ and with\/
$\|\mathsf r\|_{C^2}\le C\epsilon_g\le1$, such that $\ell'(v)=p$ for
$v=\mathsf h'(p)-\mathsf h'(p_0)$, $p\in\mathsf P'$, and such that the diffeomorphism
$F$ of\/ $\R^2$ defined by $L$ coincides with $f$ on\/ $\R\times\mathsf P''$;
\item for $(a,p)\in\R\times\mathsf P''$ and $(a',p')=f(a,p)$ the number $L(a,a')$ is the
integral of the form $p\,da-\widehat{\mathcal H}\,ds$ along the solution of the restricted
system from $(0,a,p)$ to $(d,a',p')$.
\end{enumerate}
\end{lemma}

\begin{proof}
(a) Along a solution $\dot a=\mathsf h'(p)+\partial_pg$, $\dot p=-\partial_ag$. Hence
$|p(s)-p|\le d\epsilon_g$ for $0\le s\le d$, the solution stays in\/ $\mathsf P$ if
$\epsilon_g^0$ is small, and the first inequality follows. The equations in variations
have coefficients bounded in terms of\/ $\mathsf t_+$, $C_{\mathsf h}$ and the norm of $g$
in $C^3$; integrating them over a time $d\le1$ we find that the functions
\[
 v_1(a,p)=\frac{a'-a}{d}-\mathsf h'(p),\qquad\pi_1(a,p)=\frac{p'-p}{d}
\]
are bounded by $C\epsilon_g$ in $C^1(\R\times\mathsf P')$: each of them is the mean value
over $0\le s\le d$ of a function which is a derivative of $g$ at the point of the solution
or the difference\/ $\mathsf h'(p(s))-\mathsf h'(p)$.

(b), (c) Let $\mathsf L_0(a,p)$ be the integral of (c). By the formula for the first
variation of the action, $d\mathsf L_0=p'\,da'-p\,da$. The map
$(a,p)\mapsto(a,\mathsf v)$, $\mathsf v=(a'-a)/d=\mathsf h'(p)+v_1$, is a diffeomorphism
of\/ $\R\times\mathsf P'$ onto its image, because
$\partial_p\mathsf v\ge\mathsf t_--C\epsilon_g$; it commutes with the translation of $a$
by one. In the variables $(a,\mathsf v)$
\[
 d\bigl(\mathsf L_0/d\bigr)=\pi_1\,da+p'\,d\mathsf v .
\]
Let $\ell_0$ be the Legendre transform of\/ $\mathsf h$ on the interval\/
$\mathsf h'(\mathsf P)$: $\ell_0'=(\mathsf h')^{-1}$, so that
$1/\mathsf t_+\le\ell_0''\le1/\mathsf t_-$. Then
$\mathsf r_0=\mathsf L_0/d-\ell_0(\mathsf v)$ satisfies
\[
 \partial_a\mathsf r_0=\pi_1,\qquad
 \partial_{\mathsf v}\mathsf r_0=p'-(\mathsf h')^{-1}(\mathsf v)
 =d\,\pi_1+p-(\mathsf h')^{-1}\bigl(\mathsf h'(p)+v_1\bigr),
\]
and both expressions are bounded by $C\epsilon_g$ in $C^1$ as functions of $(a,p)$, hence
of $(a,\mathsf v)$. The function\/ $\mathsf r_0$ itself is bounded by $C\epsilon_g$. Indeed,
along the solution
$p\,\dot a-\mathsf h(p)=\ell_0(\dot a)-e_1$ with
$0\le e_1\le(\dot a-\mathsf h'(p))^2/(2\mathsf t_-)\le\epsilon_g^2/(2\mathsf t_-)$, by the
properties of the Legendre transform; the mean value of $\ell_0(\dot a)$ over $0\le s\le d$
differs from $\ell_0(\mathsf v)$, where\/ $\mathsf v$ is the mean value of $\dot a$, by at
most $\sup|\dot a-\mathsf v|^2/(2\mathsf t_-)\le C\epsilon_g^2$; and the mean value of $g$
is at most $\epsilon_g$. Hence\/ $|\mathsf r_0|\le\epsilon_g+C\epsilon_g^2$, and no constant
has to be subtracted; in particular the bound does not depend on the lengths of the
intervals. The function\/ $\mathsf r_0$ is of period one in $a$, since the restricted
system is. Thus\/ $\|\mathsf r_0\|_{C^2}\le C\epsilon_g$ on the image of\/
$\R\times\mathsf P'$. Finally we put $v=\mathsf v-\mathsf h'(p_0)$ and extend the function
$\ell(v)=\ell_0(v+\mathsf h'(p_0))$ from the interval which corresponds to\/ $\mathsf P'$
to the whole line so that $\ell''$ is constant outside this interval. Let\/
$\mathsf P''\Subset\mathsf P^\flat\Subset\mathsf P^\sharp\Subset\mathsf P'$ be the intervals
whose ends divide the gaps between the ends of\/ $\mathsf P''$ and of\/ $\mathsf P'$ into
three equal parts, and let $\chi(v)$ be a cut-off function which is equal to one on the
interval\/ $\mathsf h'(\mathsf P^\flat)-\mathsf h'(p_0)$ and vanishes outside\/
$\mathsf h'(\mathsf P^\sharp)-\mathsf h'(p_0)$. For small $\epsilon_g^0$ and for every $a$
the values of\/ $\mathsf v$ on $\{a\}\times\mathsf P'$ cover\/
$\mathsf h'(\mathsf P^\sharp)$, by (a); so the function\/ $\mathsf r=\chi\,\mathsf r_0$,
extended by zero, is defined and of class $C^2$ on the plane, with\/
$\|\mathsf r\|_{C^2}\le C\epsilon_g$; for small $\epsilon_g^0$ the condition
\eqref{eq:tw-small} holds and $C\epsilon_g\le1$. We put
$C_L=0$. On the set where $\chi=1$ the function $L$ is\/ $\mathsf L_0$, so the map defined
by $L$ coincides with $f$ there; by (a) this set contains the pairs $(a,a')$ which come
from\/ $\R\times\mathsf P''$.
\end{proof}

The classes of the variational theory are the values of the momentum: by (b) the number
$v_c$ of Section~\ref{ss:tw-step} is\/ $\mathsf h'(c)-\mathsf h'(p_0)$ for
$c\in\mathsf P'$, and $\Omega+d\,v_c=d\,\mathsf h'(c)$. The rotation number $\rot$ is a
continuous function of the class \textup{(}Proposition~\ref{prop:tw-alpha}\textup{)}, and
by Proposition~\ref{prop:tw-order}\,(d) it tends to $\pm\infty$ with $c$, because $v_c$
does \textup{(}$\ell'$ is an increasing diffeomorphism of\/ $\R$ onto $\R$\textup{)}; so
every rational number $M/q$ is the rotation number of a class, and
Lemma~\ref{lem:tw-periodic} applies to every pair of coprime integers $M$, $q\ge1$.

\subsection{The action form and the cycles of the level}\label{ss:ring-action}
By \eqref{eq:ring-reduced} and \ref{T1r},
\[
 (\Xi\circ\imath)^*\lambda=c_\Xi\,\sigma\,\bigl(p\,da-\widehat{\mathcal H}\,ds\bigr)
 +\imath^*\beta_\Xi+d\bigl(c_\Xi\,\mathfrak G+R_\Xi\circ\imath\bigr).
\]
The first cohomology of $(\R/d\Z)\times\T\times\mathsf P$ is generated by $ds$ and $da$.
Hence there are constants $\beta_s,\beta_a$ and a function $V$ on this set such that
\begin{equation}\label{eq:ring-forms}
 p\,da-\widehat{\mathcal H}\,ds=\mu\,(\Xi\circ\imath)^*\lambda+\beta_s\,ds+\beta_a\,da+dV,
 \qquad\mu=\frac{1}{c_\Xi\,\sigma} .
\end{equation}
The number $\mu$ is the \emph{multiplier} of the twist chart \textup{(}not to be confused
with the multipliers of a cycle\textup{)}.

\begin{lemma}[action and generating function]\label{lem:ring-action}
In the situation of Lemma~\ref{lem:ring-gf}, for $(a,p)\in\R\times\mathsf P''$ and
$(a',p')=f(a,p)$,
\begin{equation}\label{eq:ring-L}
 L(a,a')=\mu\,\mathcal I(a,p)+V(d,a',p')-V(0,a,p)+\beta_a\,(a'-a)+\beta_s\,d ,
\end{equation}
where $\mathcal I(a,p)$ is the integral of the action form $\lambda$ along the arc of the
orbit of $\phi^t$ which is the image of the solution from $(0,a,p)$ to $(d,a',p')$.
Consequently, if $(a_i,p_i)_{0\le i\le q}$ is an orbit of $f$ in\/ $\R\times\mathsf P''$
with $a_q=a_0+M$, $p_q=p_0$, where $M$ is an integer and $q$ is the smallest positive
integer with this property for some integer $M$, then the image of the corresponding
solution is a cycle $\gamma$ in $\Reg$, described once, and
\begin{equation}\label{eq:ring-sum}
 \sum_{0\le i<q}L(a_i,a_{i+1})=\mu\,\mathcal A(\gamma)+\beta_a\,M+\beta_s\,d\,q .
\end{equation}
\end{lemma}

\begin{proof}
The first formula is the integral of \eqref{eq:ring-forms} along the solution, by
Lemma~\ref{lem:ring-gf}(c). In the sum the terms with $V$ cancel, because $V$ is periodic
in $s$ and in $a$. The solution on $[0,qd]$ is a simple closed curve in the domain of\/
$\imath$, and\/ $\Xi\circ\imath$ is injective, so the cycle is described once.
\end{proof}

\begin{proposition}[cycles on the graph]\label{prop:ring-cycles}
Let a twist chart of class $C^3$ in $\Reg$ be given, in the situation of
Lemma~\ref{lem:ring-gf}, and let $(a_i,p_i)$ be an orbit of $f$ as in
Lemma~\ref{lem:ring-action}, with the cycle $\gamma$.
\begin{enumerate}[label=\textup{(\alph*)},leftmargin=*]
\item The multipliers of $\gamma$ are the two eigenvalues of the derivative of $f^q$ at
$(a_0,p_0)$ and $2(m-1)$ numbers which do not lie on the unit circle. Thus $\gamma$ is
hyperbolic if and only if the periodic point is a hyperbolic point of the map $f^q$ of the
annulus; its stable and unstable manifolds near $\gamma$ are then the unions of the
strong stable, respectively unstable, fibres of the points of the stable, respectively
unstable, curve of the periodic point on the graph.
\item If\/ $\Reg$ satisfies \ref{Pe1} and the sequence $(a_i)$ minimizes the function
$W_{M,q}$ of Section~\ref{ss:tw-unique} among the periodic sequences of type $(M,q)$, then
$\gamma$ is hyperbolic, and the trace of the derivative of $f^q$ at $(a_0,p_0)$ is greater
than two.
\item If\/ $\Reg$ satisfies \ref{Pe2} and every minimizer of $W_{M,q}$, with $M$ and $q$
coprime, corresponds to an orbit of $f$ in\/ $\R\times\mathsf P''$, then the hypothesis
$(\mathrm U_{M/q})$ of Section~\ref{ss:tw-unique} holds: the minimizing cycle is unique.
\end{enumerate}
\end{proposition}

\begin{proof}
(a) Let $b_0=\imath(0,a_0,p_0)$ and let $T$ be the map of the solutions of the system of
the chart from $s=0$ to $s=qd$, defined near $b_0$ on the slice $s=0$; by
Lemma~\ref{lem:ring-reduced} it is conjugate to the return map of a local section of the
level at the point\/ $\Xi(b_0)$ of $\gamma$. It fixes $b_0$, maps the graph to itself, where
it is $f^q$, and by \ref{T4r} it maps the fibre\/ $\mathsf W^s(0,a_0,p_0,\cdot)$ into
itself near $b_0$, contracting it to $b_0$ under the iterations, and the same for $T^{-1}$
and the unstable fibre. Hence the tangent plane of the graph and the tangent spaces of the
two fibres at $b_0$ are invariant under $DT(b_0)$. By the derivative bounds of \ref{T4r},
applied to the periodic solution in both directions of the time, the eigenvalues of
$DT(b_0)$ on the tangent plane of the graph have absolute values in
$[e^{-\mu_fqd/8},e^{\mu_fqd/8}]$, those on the tangent space of the stable fibre at most
$e^{-3\mu_fqd/4}$, and those on the tangent space of the unstable fibre at least
$e^{3\mu_fqd/4}$. Invariant subspaces on which the spectra lie in disjoint annuli are
independent, so the three subspaces span the tangent space of the slice, of dimension
$2+2(m-1)=2m$. This gives the multipliers. If the periodic point is hyperbolic on the
graph, let $S$ be its local stable arc. The points\/ $\mathsf W^s(0,a,p,\xi)$ with
$(a,p)\in S$ and $|\xi|<r_f/C_f$ form an embedded manifold of dimension $1+(m-1)=m$ in the
slice, since\/ $\mathsf W^s$ is an embedding, and by \ref{T4r} the forward orbits under $T$
of those near $b_0$ stay near $b_0$ and tend to it. Hence these points lie in the local
stable manifold of $T$ at $b_0$, an embedded disc of the same dimension $m$, and by the
invariance of domain the two coincide near $b_0$; the same holds for the unstable one.

(b) By \ref{Pe1} and (a), $1$ is not an eigenvalue of the derivative of $f^q$ at the
point. The orbit lies in the set where $f$ coincides with the map defined by $L$, so
Proposition~\ref{prop:tw-hyperbolic} applies.

(c) By Lemma~\ref{lem:tw-periodic}, which applies by the remark after
Lemma~\ref{lem:ring-gf}, a minimizer of $W_{M,q}$ with coprime $M$, $q$ has
exactly $q$ points on the annulus, so $q$ is the smallest period and
\eqref{eq:ring-sum} holds. For two minimizers the sums are equal, hence so are the actions
of the two cycles. By \ref{Pe2} the cycles coincide, and so do the orbits of $f$, since\/
$\Xi\circ\imath$ is injective and the cycle meets the section $s=0$ of the graph in the
orbit of $f$.
\end{proof}

\subsection{Invariant circles and rings}\label{ss:ring-rings}
The annuli on which the variational theory is applied must be invariant under the true
step: only then every orbit which the theory produces is an orbit of the system. Their
boundaries are invariant circles, which are provided by the following theorem on twist
maps of finite smoothness. Its proof is given in Part~VII, together with the proof of the
analogous statement for the maps with zero mean twist which appear at the folds; the two
proofs use one iteration scheme and do not depend on the results of the present part.

\begin{theorem}[invariant circles]\label{thm:ring-kam}
There is an integer $k_{\mathrm K}\ge4$ with the following property. Let\/
$0<\mathsf t_-\le\mathsf t_+$, $C_{\mathsf h}>0$, $\varrho>0$ and
$\gamma_{\mathrm K},\epsilon\in(0,1)$ be given. There is $\varepsilon_{\mathrm K}>0$ such
that for every $d\in(0,1]$, all numbers $p_1\le p_2$, every function\/ $\mathsf h$ of class
$C^{k_{\mathrm K}+1}$ on an interval\/ $\mathsf P\supset[p_1-2\varrho,p_2+2\varrho]$ with\/
$\mathsf t_-\le\mathsf h''\le\mathsf t_+$ and\/
$\|\mathsf h''\|_{C^{k_{\mathrm K}-1}}\le C_{\mathsf h}$, and every function $g(s,a,p)$ on
$(\R/d\Z)\times\T\times\mathsf P$ which is continuous in $(s,a,p)$ together with its
derivatives with respect to $(a,p)$ of orders at most $k_{\mathrm K}$ and satisfies
$\sup_s\|g(s,\cdot)\|_{C^{k_{\mathrm K}}(\T\times\mathsf P)}\le\varepsilon_{\mathrm K}$, the
step $f$ of the
Hamiltonian\/ $\mathsf h+g$ has the following invariant circles. There is a closed set\/
$\mathsf D_{\mathrm K}\subset[p_1-\varrho,p_2+\varrho]$ without isolated points, whose
complement in this interval has measure at most
$\gamma_{\mathrm K}\,(p_2-p_1+2\varrho)$, and for every $p_\circ\in\mathsf D_{\mathrm K}$
there is a function $u_{p_\circ}$ on $\T$ of class $C^1$ such that:
\begin{enumerate}[label=\textup{(\alph*)},leftmargin=*]
\item the circle $\Gamma(p_\circ)=\{p=p_\circ+u_{p_\circ}(a)\}$ is invariant under $f$, and
$f$ on it is topologically conjugate to the rotation by the number $d\,\mathsf h'(p_\circ)$,
which is irrational and is the rotation number of the lift $f$;
\item $\|u_{p_\circ}\|_{C^1}\le\epsilon$, and\/
$|u_{p_\circ}(a)-u_{p_\circ'}(a)|\le\epsilon\,|p_\circ-p_\circ'|$ for
$p_\circ,p_\circ'\in\mathsf D_{\mathrm K}$ and all $a$.
\end{enumerate}
\end{theorem}

By (b) the circles $\Gamma(p_\circ)$ are pairwise disjoint and ordered as their centres,
and a set of centres of positive measure gives a set of circles whose union has positive
area: for a measurable set\/ $\mathsf D'\subset\mathsf D_{\mathrm K}$ the area of the union
of the circles $\Gamma(p_\circ)$, $p_\circ\in\mathsf D'$, is at least
$(1-\epsilon)\,|\mathsf D'|$. A centre which is a point of density of\/
$\mathsf D_{\mathrm K}$ is a limit of centres from both sides.

\begin{definition}\label{def:ring}
A \emph{ring} of a twist chart of class $C^k$, $k\ge k_{\mathrm K}$, in the situation of
Theorem~\ref{thm:ring-kam} \textup{(}its functions\/ $\mathsf h$ and $g$ satisfy the
hypotheses of the theorem\textup{)}, is a set
\[
 \fA=\bigl\{(a,p):\ p_-+u_{p_-}(a)\le p\le p_++u_{p_+}(a)\bigr\}\subset\T\times\mathsf P'',
\]
where $\Gamma(p_-)$, $\Gamma(p_+)$ are two circles given by Theorem~\ref{thm:ring-kam}
with one number $\epsilon$, possibly for two different intervals $[p_1,p_2]$, whose centres
satisfy $p_+-p_->2\epsilon$; these circles are its \emph{edges}. For a number
$\delta_g>0$ the classes $c$ with $p_-+\delta_g\le c\le p_+-\delta_g$ are the
\emph{$\delta_g$-inner classes} of the ring.
\end{definition}

A ring is invariant under $f$ and $f^{-1}$. Indeed, $f$ is a homeomorphism of\/ $\fA$ onto
its image which maps each edge onto itself. The image of the interior is connected, open
in the plane by the invariance of domain, disjoint from the edges, and its closure
contains both edges; hence it is contained in the component of the complement of the
edges which lies between them. The same holds for $f^{-1}$. Therefore the solutions of the
restricted system which start in a ring are defined for all times, and their images
under\/ $\Xi\circ\imath$ are orbits of $\phi^t$ which stay in $\Reg$ for all times. The
union of these solutions is the \emph{suspension} of the ring; it is a compact invariant
subset of the graph.

\begin{proposition}[the classes of a ring]\label{prop:ring-classes}
Let a twist chart of class $C^{k_{\mathrm K}}$ be given, in the situation of
Lemma~\ref{lem:ring-gf} and of Theorem~\ref{thm:ring-kam} with $\epsilon\le\frac14\delta_g$,
and let\/ $\fA$ be a ring. There is a constant $C_\circ$, depending only on\/
$\mathsf t_\pm$ and non-increasing in $\mathsf t_-$ for a fixed $\mathsf t_+$
\textup{(}for instance $C_\circ=16\max\{1,\sqrt{\mathsf t_+}/\mathsf t_-\}+1$\textup{)},
such that if
\begin{equation}\label{eq:ring-gap}
 \delta_g\ge C_\circ\,\sqrt{\epsilon_g'},\qquad\epsilon_g'=\|\mathsf r\|_{C^1},
\end{equation}
then for every $\frac12\delta_g$-inner class $c$ of the ring:
\begin{enumerate}[label=\textup{(\alph*)},leftmargin=*]
\item every calibrated half-orbit of a backward or a forward solution of class $c$ for
the function $L$, including its end momentum, lies in the interior of\/ $\fA$; in
particular it is a half-orbit of the step $f$, and its image is a half-orbit of $\phi^t$
in $\Reg$;
\item $|\rot(c)-d\,\mathsf h'(c)|\le2d\sqrt{\mathsf t_+\,\epsilon_g'}$;
\item if\/ $\Reg$ satisfies the periodic exclusions \ref{Pe1}, \ref{Pe2} and $\rot(c)$ is
a rational number $M/q$, then $(\mathrm U_{M/q})$ holds, the minimizing cycle lies in the interior
of\/ $\fA$ and corresponds to a hyperbolic cycle in $\Reg$.
\end{enumerate}
\end{proposition}

\begin{proof}
(a) The edges are graphs of functions $h_\pm$ with\/ $|h_\pm-p_\pm|\le\epsilon$,
invariant under the map $F$ defined by $L$, which coincides with $f$ on them. For a
$\frac12\delta_g$-inner class, $\max h_-+\frac14\delta_g\le c\le\min h_+-\frac14\delta_g$.
The twist bounds of $\ell$ are $1/\mathsf t_+$ and $1/\mathsf t_-$, and
$\eta_{\mathsf r}\le\epsilon_g'$, $\eta'_{\mathsf r}\le2\epsilon_g'$, with the norms of
Section~\ref{ss:conventions}. Hence the hypotheses of
Proposition~\ref{prop:tw-local} hold with the gap $\frac14\delta_g$ if
\[
 \tfrac14\,\delta_g>4\,\epsilon_g',\qquad
 \tfrac14\,\delta_g>\frac{4}{\mathsf t_-}\sqrt{\mathsf t_+\,\epsilon_g'} ,
\]
which follows from \eqref{eq:ring-gap} for every
$C_\circ>16\max\{1,\sqrt{\mathsf t_+}/\mathsf t_-\}$, since $\delta_g>0$ and
$\epsilon_g'\le1$ by Lemma~\ref{lem:ring-gf}\,(b): if $\epsilon_g'>0$, then
$16\epsilon_g'\le16\sqrt{\epsilon_g'}<\delta_g$ and
$(16/\mathsf t_-)\sqrt{\mathsf t_+\epsilon_g'}<\delta_g$. The ring is invariant, so the
whole orbit of a point of the half-orbit lies in it, and $F=f$ there.
(b) is Proposition~\ref{prop:tw-order}(d) and the remark after Lemma~\ref{lem:ring-gf}.
(c) By Lemma~\ref{lem:tw-periodic} every minimizer of $W_{M,q}$ is calibrated by a solution
of class $c$, so by (a) it corresponds to an orbit of $f$ in the interior of the ring.
Proposition~\ref{prop:ring-cycles}(c) gives $(\mathrm U_{M/q})$, and
Proposition~\ref{prop:ring-cycles}(b) the hyperbolicity.
\end{proof}

Under the hypotheses of (c), for an interior class of a rational plateau the cycle in
$\Reg$ which corresponds to its anchor is called the \emph{anchor} of the class as well.

\subsection{The sides of a twist chart and the labels}\label{ss:ring-sides}
Let a twist chart be given. A point of $W^s_{\mathrm{loc}}$ lies on the strong stable fibre
of exactly one point of the graph, its base; we denote by
$\tilde\pi^s:W^s_{\mathrm{loc}}\to(\R/d\Z)\times\T\times\mathsf P$ the map which sends a point
to the coordinates of its base, and by $\tilde\pi^u$ the analogous map of
$W^u_{\mathrm{loc}}$. These maps are of class $C^1$.

\begin{proposition}[the forms on the sides]\label{prop:ring-sides}
On $W^s_{\mathrm{loc}}$ and on $W^u_{\mathrm{loc}}$
\[
 d\bigl(\vartheta-\mathcal K\,ds\bigr)\big|_{W^s_{\mathrm{loc}}}
 =\sigma\,(\tilde\pi^s)^*\,d\bigl(p\,da-\widehat{\mathcal H}\,ds\bigr),\qquad
 d\bigl(\vartheta-\mathcal K\,ds\bigr)\big|_{W^u_{\mathrm{loc}}}
 =\sigma\,(\tilde\pi^u)^*\,d\bigl(p\,da-\widehat{\mathcal H}\,ds\bigr)
\]
at the points\/ $\mathsf W^s(s_0,a,p,\xi_0)$, respectively\/ $\mathsf W^u(s_0,a,p,\xi_0)$,
with\/ $|\xi_0|<r_f/C_f$, whose bases have solutions of the restricted system defined for
all $s\ge s_0$, respectively for all $s\le s_0$, and at the images of these points under the
flow of the system of the chart in the positive, respectively negative, time; in
particular, at such points whose bases lie in the suspension of a ring.
\end{proposition}

\begin{proof}
Let $\tilde z_0=\mathsf W^s(s_0,a,p,\xi_0)$ be a point of the first kind, with the base
$b_0$, and let $u_1,u_2$ be tangent vectors of $W^s_{\mathrm{loc}}$ at $\tilde z_0$. It
suffices to consider vectors which are
tangent to the slice $s=s_0$: the vector fields of the two systems span the kernels of the
two forms in question, and $\tilde\pi^s$ maps the first of them to the second. The form
$\varpi=d(\vartheta-\mathcal K\,ds)$ is invariant under the flow of the vector field of the
system of the chart on\/ $\widetilde{\mathcal V}$, and the form
$\hat\varpi=d(p\,da-\widehat{\mathcal H}\,ds)$ under the flow of the restricted system. By
\ref{T2r} and \ref{T4r} the first flow maps fibres to fibres over the second one, so
$\tilde\pi^s$ commutes with the flows. Let $u_i(s)$ be the images of $u_i$ under the flow
at the time $s$ and $w_i(s)=D\imath\,D\tilde\pi^s\,u_i(s)$ the corresponding vectors
tangent to the graph. By \ref{T4r},
$|u_i(s)-w_i(s)|\le Ce^{-\frac34\mu_f(s-s_0)}$ and\/
$|w_i(s)|\le Ce^{\frac18\mu_f(s-s_0)}$, and the distance between the points of
application is at most $Ce^{-\mu_f(s-s_0)}$. The vectors $u_i(s)$, $w_i(s)$ are tangent to
the slice of the time $s$, on which $\varpi$ coincides with $d\vartheta$, and the
coefficients of $d\vartheta$ are of class $C^1$ on a compact set which contains the fibres
\textup{(}Definition~\ref{def:ring-twist}\textup{)}, so
\[
 \bigl|\varpi(u_1(s),u_2(s))-\varpi(w_1(s),w_2(s))\bigr|
 \le C\,e^{-(\frac34-\frac18)\mu_f(s-s_0)}+C\,e^{-(1-\frac28)\mu_f(s-s_0)}
 \longrightarrow0 .
\]
Both terms on the left do not depend on $s$, and
$\imath^*\varpi=\sigma\hat\varpi$ by \ref{T1r}. This is the first identity at $\tilde z_0$.
At an image $\tilde z_1$ of\/ $\tilde z_0$ under the flow at a time $t\ge0$ the vectors
tangent to $W^s_{\mathrm{loc}}$ and to the slice are the images of such vectors at
$\tilde z_0$, because by \ref{T4r} the flow maps a neighbourhood of\/ $\tilde z_0$ in
$W^s_{\mathrm{loc}}$ into $W^s_{\mathrm{loc}}$; so the same argument applies, with the
vectors $u_i(s)$, $s\ge s_0+t$. The second identity is obtained in the negative time.
\end{proof}

A point of $W^s_{\mathrm{loc}}$ or of $W^u_{\mathrm{loc}}$ is identified with a point of the
annulus as follows. We lift the time to $\R$. Let $\tilde z$ be a point of
$W^s_{\mathrm{loc}}$ at the lifted time $s$ whose base lies in the suspension of a ring,
and let $n$ be an integer. The \emph{label of $\tilde z$ read at the index $n$} is the
point $(a,p)$ of the ring at which the solution of the restricted system through the base
of $\tilde z$ arrives at the time $nd$. The labels read at the indices $n$ and $n+1$ are
related by the step $f$. The same definition is used for $W^u_{\mathrm{loc}}$. For a point
of the images of $W^s_{\mathrm{loc}}$, $W^u_{\mathrm{loc}}$ under the flow of the system
of the chart, as long as it is defined, the label is that of the point of
$W^s_{\mathrm{loc}}$, $W^u_{\mathrm{loc}}$ from which it comes; it is well defined by the
uniqueness of the base in \ref{T4r}. A solution of the system of the chart which passes
through a point\/ $\tilde z=\mathsf W^s(s,a,p,\xi)$ with\/ $|\xi|<r_f/C_f$, or through an
image of such a point under the flow in the positive time, approaches the solution on the
graph which passes through its label, by \ref{T4r}; by
Proposition~\ref{prop:ring-cycles}(a), if the label lies on the
stable curve of a hyperbolic periodic point of the ring, the image of $\tilde z$ under\/
$\Xi$ belongs to the stable set $W^s_{\Reg}$ of the corresponding cycle, provided that the
orbit stays in $\Reg$, which is the case when the solution stays in the domain of the
chart.

By Proposition~\ref{prop:ring-sides}, on a submanifold of
$W^s_{\mathrm{loc}}$ which lies in a slice $s=\mathrm{const}$ the restriction of
$d\vartheta$ is $\sigma$ times the pull-back of the area form $dp\wedge da$ by the label
map read at any index, at the points to which the proposition applies, because the maps of
the restricted system from one time to another preserve this form.

\subsection{Restricted charts}\label{ss:ring-restricted}
In two situations a twist chart is built not on an open piece of the level but on an
invariant graph obtained by a preliminary elimination: at the free turns for $n\ge4$, where
the common pairs are eliminated first \textup{(}Section~\ref{sec:freeturn}\textup{)}, and
on the strips along the old walls for $n\ge4$, where the senior pair is eliminated first
\textup{(}Proposition~\ref{prop:senior}\textup{)}. The notions of this section extend to
this case as follows.

Let\/ $(\mathbb V_1,\vartheta_1,d,\Xi_1)$ be a reduced chart of\/ $\Reg$ in which\/
$\mathbb V_1$ contains the product\/ $\mathbb D_1$ of an open set\/ $\mathbb W$ of the space
of $q$ pairs $w=(Y,J)$, $1\le q<m$, and of the ball\/ $|\zeta_1|<3\rho_1$ of the space of
the remaining $m-q$ pairs, with $\vartheta_1=J\cdot dY+P_1\cdot dx_1$, such that\/ $\Xi_1$
is injective on\/ $\mathbb D_1\times(\R/d\Z)$, and let its Hamiltonian satisfy the
hypotheses of Theorem~\ref{thm:hyp} with an order $r_1$ over\/ $\mathbb W$, in the sense of
Remark~\ref{rem:hyp}(2). \textup{(}In the two situations named above the angles $x_1$ of
the eliminated pairs are defined on a lift, and two points of\/
$\mathbb D_1\times(\R/d\Z)$ with the same image differ by a nonzero integer vector of
$x_1$; the injectivity holds because $\rho_1\le1/6$ is taken there, so that
$|x_1|<1/2$ on\/ $\mathbb D_1$, see Propositions~\ref{prop:senior}
and~\ref{prop:turn-graph}.\textup{)} The theorem gives a graph $\zeta_1=\mathsf Z_1(s,w)$,
the canonization $\Psi_s$, the parametrization\/
$\imath_1(s,\hat w)=(\Psi_s(\hat w),\mathsf Z_1(s,\Psi_s(\hat w)),s)$, the restricted
Hamiltonian $\widehat{\mathcal H}_1(s,\hat w)$, the function\/ $\mathfrak G_1$ of
\eqref{eq:hyp-form} and the fibres. Let\/ $\mathbb W'$ be an open set of the coordinates
$\hat w$ such that $\Psi_s(\mathbb W')$ lies, for every $s$, in a part of\/ $\mathbb W$ over
which nothing has been modified by the extension. The quadruple
\[
 \bigl(\mathbb W',\ \hat J\cdot d\hat Y,\ d,\ \Xi_1\circ\imath_1\bigr)
\]
is called a \emph{restricted chart} of\/ $\Reg$, and the graph is its \emph{first graph}. By
\eqref{eq:hyp-form} it satisfies \eqref{eq:ring-reduced} with the Hamiltonian
$\mathcal K=\widehat{\mathcal H}_1$, with the constant $c_\Xi$ of the chart\/ $\Xi_1$, the
closed form $\imath_1^*\beta_{\Xi_1}$ and the function
$R_{\Xi_1}\circ\imath_1+c_\Xi\mathfrak G_1$; the inequality in \eqref{eq:ring-reduced}
holds because\/ $\Xi_1^*X$ is a positive multiple of the field of the system of\/ $\Xi_1$,
which is tangent to the first graph, and\/ $\imath_1$ preserves $s$. The map\/
$\Xi_1\circ\imath_1$ is an injective immersion whose image is tangent to $X$, and
Lemma~\ref{lem:ring-reduced} holds for it, with the same proof; equivalently, the system of
the restricted chart is the restriction of the system of\/ $\Xi_1$ to the invariant first
graph \textup{(}Theorem~\ref{thm:hyp}(b)\textup{)}. The function\/ $\widehat{\mathcal H}_1$
is of class $C^{r_1+1}$ in $\hat w$, with derivatives continuous in all the variables
\textup{(}as in the proof of Proposition~\ref{prop:ring-normal}\textup{)} and bounded as in
Theorem~\ref{thm:hyp}(b); accordingly we say that the restricted chart is of class
$C^{r_1+1}$, and this is the class with which its errors with respect to a model are
measured. By the regularity in the time stated below, $\Xi_1\circ\imath_1$ is of class
$C^{r_1+2}$, so that the restricted chart is a reduced chart of class $C^{r_1+1}$ in the
sense of Definition~\ref{def:ring-reduced}. A restricted chart of a restricted chart is
defined in the same way.

\emph{Regularity in the time.} Theorem~\ref{thm:hyp} states the regularity of its objects in
the space variables, and in the time only their continuity, respectively continuous
differentiability; this suffices for Propositions~\ref{prop:ring-normal}
and~\ref{prop:ring-family}, whose hypothesis \ref{P3} involves only the continuity in the
time. Definition~\ref{def:ring-reduced} requires more: the Hamiltonian of a reduced chart
is of class $C^2$ in all the variables, the time included. For the restricted charts of this
paper this holds. In the two situations named above the chart\/ $\Xi_1$ is the chart of
Proposition~\ref{prop:turn-first}, respectively a node chart followed by the change
\eqref{eq:senior-separation}, and the time enters these changes of variables only through
the clock angle, in trigonometric polynomials or in integrals with respect to it
\textup{(}Remark~\ref{rem:pb-classes}(2)--(4)\textup{)}, so that their classes in all the
variables are their classes in the space variables. Hence the chart\/ $\Xi_1$ and its
Hamiltonian are of class $C^{r_1+6}$ in all the variables, and so is the extension of the
Hamiltonian by the cut-off functions of the kept actions
\textup{(}Remark~\ref{rem:hyp}(2)\textup{)}. By
Lemma~\ref{lem:pb-param}(b), applied without the parameter, the graph\/ $\mathsf Z_1$ and the
fibres of the first graph are then of class $C^{r_1+3}$, and the canonization $\Psi_s$, its
inverse, the map\/ $\imath_1$, the function\/ $\mathfrak G_1$ and the difference
$\widehat{\mathcal H}_1-\mathsf h_1$ are of class $C^{r_1+2}$ in all the variables, the time
included. The hypothesis \ref{pb-ND} of that lemma is the nondegeneracy established in
Step~4 of the proof of Theorem~\ref{thm:hyp}, and the proof of the lemma uses only
Section~\ref{sec:nhim} and the differentiable dependence of the solutions of differential
equations on parameters. The argument given for the fold charts in
Section~\ref{ss:fx-setting}, which uses nothing specific to the folds, gives the same. In
particular $\mathcal K=\widehat{\mathcal H}_1$ is of class $C^2$ in all the variables. The
bounds for the derivatives with respect to the time depend on $d$; these derivatives are
used only qualitatively, in the proof of Lemma~\ref{lem:ps-variation} and through the time
component $-\sigma\mathcal K$ of the coordinates $\lambda$ of the sections of the passages
\textup{(}Propositions~\ref{prop:edges-passage} and~\ref{prop:models-passage}\textup{)},
and no estimate depends on them.

A \emph{twist chart on a restricted chart} is defined as in
Definition~\ref{def:ring-twist}, with the restricted chart in place of the reduced chart
and with $q$ in place of $m$: the tube and the fibres lie in the domain of the restricted
chart, that is, in the first graph, and the fibres have the dimension $q-1$.
Propositions~\ref{prop:ring-normal} and~\ref{prop:ring-family},
Lemmas~\ref{lem:ring-gf} and~\ref{lem:ring-action}, Definition~\ref{def:ring},
Propositions~\ref{prop:ring-classes}(a), (b) and~\ref{prop:ring-sides} and the definition of
the labels concern only the system of the chart, and they hold without changes \textup{(}in
the proof of Proposition~\ref{prop:ring-family} the map\/ $\Xi\circ(\Phi\times\id)$ is then
an injective immersion whose image is tangent to $X$\textup{)}. The relation with the level
is given by the following statement.

\begin{proposition}\label{prop:ring-restricted}
Let a twist chart on a restricted chart be given, with the first graph of the chart\/
$\Xi_1$ and the number $\rho$ of Theorem~\ref{thm:hyp} for the first elimination.
\begin{enumerate}[label=\textup{(\alph*)},leftmargin=*]
\item \emph{Full stay.} Every solution of the system of the chart\/ $\Xi_1$ which is
defined for all $s\in\R$, satisfies\/ $|\zeta_1(s)|\le\rho$, $w(s)\in\mathbb W'$, and
whose projection to the first graph along $\zeta_1$ lies in the image of the tube of the
twist chart, is the image of a solution of the restricted system of the twist chart.
\item \emph{Cycles.} Proposition~\ref{prop:ring-cycles} and
Proposition~\ref{prop:ring-classes}\textup{(c)} hold, with the following change in
Proposition~\ref{prop:ring-cycles}\textup{(a)}: the multipliers of $\gamma$ are the two
eigenvalues of the derivative of $f^q$, the $2(q-1)$ numbers which come from the fibres of
the twist chart, and $2(m-q)$ numbers which come from the fibres of the first graph; the
numbers of the last two groups do not lie on the unit circle. The stable manifold of a
hyperbolic cycle near the cycle is the union of the strong stable fibres of the first
graph over the points of the stable manifold of the cycle in the first graph.
\item \emph{Links.} If a solution of the system of the restricted chart is asymptotic in
the past to the solution of a hyperbolic periodic point of a ring and in the future to
that of another one, and its image under\/ $\Xi_1\circ\imath_1$ lies in $\Reg$, then this
image is an orbit in the intersection of the unstable set of the first cycle and of the
stable set of the second one in $\Reg$.
\end{enumerate}
\end{proposition}

\begin{proof}
(a) By Theorem~\ref{thm:hyp}(a) the solution lies on the first graph, and its coordinates
$\hat w(s)$ form a solution of the system of the restricted chart which stays in the tube
of the twist chart; \ref{T3r} applies. (b) Let $b_0$ be the periodic point on the first
graph, and $T$ the map of the solutions of the system of the chart\/ $\Xi_1$ from the slice
$s=0$ to the slice $s=qd$, defined near $b_0$; it is conjugate to the return map of a local
section of the level \textup{(}Lemma~\ref{lem:ring-reduced}\textup{)}, and it preserves the
first graph. By Theorem~\ref{thm:fibres}(a), (b) for the cut-off system of the first
elimination, applied to the periodic solution in both directions of the time, $T$ maps the
strong stable fibre of the first graph through $b_0$ into itself near $b_0$, contracting it,
and the eigenvalues of $DT(b_0)$ on its tangent space have absolute values at most
$e^{-(\mu_1-\mu_0)qd}$; those on the tangent space of the strong unstable fibre are at least
$e^{(\mu_1-\mu_0)qd}$, and those on the tangent space of the first graph in the slice lie
in $[e^{-\mu_0qd},e^{\mu_0qd}]$, with the numbers $\mu_0<\mu_1-\mu_0$ of that theorem.
Hence these three invariant subspaces are independent and span the tangent space of the
slice, and the eigenvalues on the tangent space of the first graph are given by
Proposition~\ref{prop:ring-cycles}(a), applied inside the first graph. This gives the
multipliers. Let the cycle be hyperbolic, and let $S$ be the local stable manifold of $b_0$
for the restriction of $T$ to the first graph, an embedded disc of dimension $q$. The map
which sends a point $c\in S$ and a small vector $\xi_1$ of the stable subspace of the first
elimination to the point of the strong stable fibre of the first graph over $c$ with the
fibre coordinate $\xi_1$ is continuous and injective, because a point of a fibre determines
its base \textup{(}Theorem~\ref{thm:fibres}(c)\textup{)} and the fibre coordinate. By
Theorem~\ref{thm:fibres}(a) the forward orbits under $T$ of its values near $b_0$ stay near
$b_0$ and tend to it, so these values lie in the local stable manifold of $T$ at $b_0$, an
embedded disc of dimension $q+(m-q)=m$. By the invariance of domain the image of a
neighbourhood of $(b_0,0)$ is a neighbourhood of $b_0$ in this disc. The same holds for the
unstable manifold. Proposition~\ref{prop:ring-classes}(c) is proved as before. (c) is a
restatement of the definitions.
\end{proof}

Consequently the results of Sections~\ref{sec:passage} and~\ref{sec:common} apply to twist
charts on restricted charts: a passage is a passage for the system of the restricted
chart, its meeting set lies in the first graph, the exclusions \ref{M1}--\ref{M4},
\ref{K1}, \ref{K2} are conditions on this meeting set, and the links which are obtained
are links in $\Reg$, because the periodic exclusions refer to the level. In
Proposition~\ref{prop:common} the condition that a cycle lies on the graph of a chart is
verified by means of (a).

\IfFileExists{sections/34-passage.tex}{\section{The passage through a loop}\label{sec:passage}

On an invariant ring of a twist chart the anchors of close classes must be joined by links.
If the backward and the forward solution of a class differ, the link is found inside the ring
\textup{(}Proposition~\ref{prop:tw-connection}\textup{)}. If they coincide, the ring contains
an invariant graph $\Gamma_c$ which no orbit of the ring crosses. The orbit we look for then
leaves the ring along its unstable side, passes through a section placed in the middle of a
homoclinic loop, and returns along the stable side. The point of the section is found as a
minimum of a function on the configuration space of the section, built from the actions of
the two sides; it is a variational form of the scattering map. All the hypotheses on the loop
are collected in the definition of a \emph{passage}, which is verified on the edges and at
the nodes in the last sections of this part.

\subsection{The setting}\label{ss:ps-setting}

Throughout the section a twist chart of class $C^k$, $k\ge k_{\mathrm K}$, in $\Reg$ is fixed,
with the notation of Definition~\ref{def:ring-twist}, in the situation of
Lemma~\ref{lem:ring-gf} \textup{(}with intervals $\mathsf P''\Subset\mathsf P'\Subset\mathsf P$
and $\epsilon_g\le\epsilon_g^0$\textup{)} and of Theorem~\ref{thm:ring-kam} with
$\epsilon\le\frac14\delta_g$. We denote by $f$ its step, by $L$ the step function of
Lemma~\ref{lem:ring-gf}, by $F$ the diffeomorphism of\/ $\R^2$ defined by $L$
\textup{(}Lemma~\ref{lem:tw-step}\textup{)}, and by $\fA$ a ring with the edges
$\{p=e_\pm(a)\}$, $e_\pm(a)=p_\pm+u_{p_\pm}(a)$, so that
$\fA=\{e_-(a)\le p\le e_+(a)\}$; we assume the gap condition \eqref{eq:ring-gap}. Angles are
lifted to $\R$ whenever convenient; the lift of $f$ is that of Section~\ref{ss:ring-step}, and
$\fA$ is identified with its preimage in $\R\times\mathsf P''$ when lifted angles are used. We
write $\omega=dp\wedge da$,
\[
 \mathcal A=\vartheta-\mathcal K\,ds,\qquad
 \mathsf C^\circ=(p_-+\tfrac12\delta_g,\,p_+-\tfrac12\delta_g);
\]
the constant $C_L$ of the step function is zero \textup{(}Lemma~\ref{lem:ring-gf}\textup{)},
and \eqref{eq:tw-K} reads $U(y)-U(x)\le L(x,y)+\aM(c)$. We use the following facts.

\begin{enumerate}[label=\textup{(F\arabic*)},leftmargin=*]
\item\label{ps-F1} The step $f$ maps $\fA$ and its interior onto themselves
\textup{(}Section~\ref{ss:ring-rings}\textup{)}, and $f=F$ on $\R\times\mathsf P''$
\textup{(}Lemma~\ref{lem:ring-gf}\,(b)\textup{)}; hence $F^{\pm1}=f^{\pm1}$ on
$\fA$, and $f$ preserves $\omega$ \textup{(}Lemma~\ref{lem:tw-step}\,(b)\textup{)}. For
$(a,p)\in\fA$ and $(a',p')=f(a,p)$, $L(a,a')$ is the integral of
$p\,da-\widehat{\mathcal H}\,ds$
along the solution of the restricted system from $(kd,a,p)$ to $((k+1)d,a',p')$, for every
$k\in\Z$ (Lemma~\ref{lem:ring-gf}\,(c) and the periodicity of $g$ in $s$).
\item\label{ps-F2} Every calibrated half-orbit of a backward or forward solution of a class
$c\in\overline{\mathsf C^\circ}$, including its end momentum, lies in the interior of $\fA$
(Proposition~\ref{prop:ring-classes}\,(a)).
\item\label{ps-F3} If\/ $\Reg$ satisfies \ref{Pe1} and \ref{Pe2}, then for every class
$c\in\mathsf C^\circ$ either $\rot(c)\notin\Q$ or $(\mathrm U_{\rot(c)})$ holds
\textup{(}Proposition~\ref{prop:ring-classes}\,(c)\textup{)}. Thus
Proposition~\ref{prop:tw-continuity}, Lemma~\ref{lem:tw-barrier},
Proposition~\ref{prop:tw-connection} and Proposition~\ref{prop:tw-density} apply to the open
interval $\mathsf C^\circ$, and the anchors of its interior classes of rational plateaux are
hyperbolic cycles in $\Reg$.
\end{enumerate}

We use the following conventions. \emph{(i) Lifted time.} $\widehat{\mathcal V}$ is the set of
the points $(\zeta,s)$, $s\in\R$, with $(\zeta,s\bmod d)\in\widetilde{\mathcal V}$, and
$T_d(\zeta,s)=(\zeta,s+d)$. The vector field $\mathcal X=\partial_s+X_{\mathcal K}$ of the
system of the chart, which is of class $C^1$ because $\mathcal K$ is of class $C^2$ in all
the variables \textup{(}Definition~\ref{def:ring-reduced}; for twist charts on restricted
charts see the regularity in the time in Section~\ref{ss:ring-restricted}\textup{)}, and
its flow $\Phi^t$, which raises the time by $t$, are defined on
$\widehat{\mathcal V}$ and commute with $T_d$; $T_d^*\mathcal A=\mathcal A$. The kernel of
$d\mathcal A$ is spanned by $\mathcal X$ (proof of Lemma~\ref{lem:ring-reduced}), so
$\iota_{\mathcal X}d\mathcal A=0$ and $(\Phi^t)^*d\mathcal A=d\mathcal A$. We put
$\mathfrak h=\mathcal A(\mathcal X)=\vartheta(X_{\mathcal K})-\mathcal K$. The maps $\imath$,
$\mathsf W^s$, $\mathsf W^u$, $\tilde\pi^s$, $\tilde\pi^u$ are lifted in the time; we write
$\mathsf W^{u}(t,x,\xi)$ for $\mathsf W^u(t\bmod d,a,p,\xi)$, $x=(a,p)$, and similarly for
$\mathsf W^s$, $\imath(t,x)$. \emph{(ii) Coordinates.} As in \ref{T4r}, points and tangent
vectors of $\mathbb V$ are compared in the linear coordinates of the covering of $\mathbb V$
by an open subset of\/ $\R^{2m}$ \textup{(}in the twist charts of Section~\ref{sec:ring},
$\mathbb V$ is an open subset of a quotient of\/ $\R^{2m}$ by a lattice of
translations\textup{)}; $|\cdot|$ is the Euclidean norm in these coordinates together with $s$.
\emph{(iii) $C^1$ on closed domains.} A map on a set $E$ which is the closure of its interior
in a manifold is of class $C^1$ if it is continuous on $E$, of class $C^1$ in the interior,
and its differential extends continuously to $E$; identities between differentials on $E$ are
understood in this sense. \emph{(iv) The restricted flow.} For $t_0,t_1\in\R$ and
$x\in\T\times\mathsf P$ let $\varphi_{t_1,t_0}(x)$ be the value at $t_1$ of the solution of the
restricted system with the value $x$ at $t_0$, where it is defined. By \ref{T2r} and the
uniqueness of solutions, $\imath(t_1,\varphi_{t_1,t_0}(x))=\Phi^{t_1-t_0}(\imath(t_0,x))$; since
$\imath$ is a $C^1$ embedding, $\varphi$ is of class $C^1$ in $(t_0,t_1,x)$ on its open domain.
Further $\varphi_{d,0}=f$ and $\varphi_{t_1+d,t_0+d}=\varphi_{t_1,t_0}$. The
\emph{suspension} of the ring is
$\fA^\sharp=\{(t,\varphi_{t,0}(y)):t\in\R,\ y\in\fA\}$; it is closed, invariant under $T_d$
and under the restricted flow, and $\fA^\sharp/T_d$ is compact (Section~\ref{ss:ring-rings}).

\begin{definition}[passage]\label{def:ps-passage}
Let\/ $\mathsf C=[c_1,c_2]\subset\mathsf C^\circ$ be a compact interval of classes, let
$0<\varrho_c\le1$, and let $\mathsf P_{\mathsf C}=(c_1-\varrho_c,c_2+\varrho_c)$, with
closure contained in $(p_-,p_+)$. A \emph{passage} for $\mathsf C$ consists of the following
objects, with the following properties.
\begin{enumerate}[label=\textup{(\alph*)},leftmargin=*]
\item \emph{The section.} An embedded hypersurface $\mathcal S\subset\widetilde{\mathcal V}$
with boundary, of class $C^1$, transversal to $\mathcal X$, numbers $j\in\{0,1\}$, $r_0>0$,
and a $C^1$
diffeomorphism of\/ $\mathcal S$ onto $\mathcal Q\times\R^m\ni(Q,\lambda)$ \textup{(}or onto
an open subset of it containing all the points used below\textup{)}, where
$\mathcal Q=(\R/d\Z)\times\T^j\times\bar B$, $\bar B$ is the closed ball of radius $r_0$ about
$0$ in $\R^{m-1-j}$ \textup{(}a point if $m-1-j=0$\textup{)}, $Q=(s,Y,z)$, and $s$ is the time
coordinate of the point, such that
\begin{equation}\label{eq:ps-section}
 \sigma\,\mathcal A|_{\mathcal S}=\lambda\cdot dQ+b_s\,ds+b_Y\,dY+dR_{\mathcal S}
\end{equation}
with constants $b_s,b_Y$ and a $C^1$ function $R_{\mathcal S}$ on $\mathcal S$
\textup{(}$Y$ and $b_Y$ are absent if $j=0$\textup{)}. We write
$\lambda=(\lambda_s,\lambda_Y,\lambda_z)$, $\hat{\mathcal Q}=\R\times\T^j\times\bar B$,
$\tilde{\mathcal Q}=\R\times\R^j\times\bar B$, $T_d(s,Y,z)=(s+d,Y,z)$, and $e_Y$ for the unit
vector of $Y$. The lift $\hat{\mathcal S}\subset\widehat{\mathcal V}$ of\/ $\mathcal S$ in the
time is identified with \textup{(}a subset of\/\textup{)} $\hat{\mathcal Q}\times\R^m$.
\item \emph{The traces.} Numbers $H$, $c_A$, $C_A$, $\tau_{\max}$ with $0<c_A\le C_A$,
$\tau_{\max}>0$ and
\begin{equation}\label{eq:ps-H}
 H\ge\tau_{\max}+2d ,
\end{equation}
a compact set $\widetilde{\mathcal V}_0\subset\widetilde{\mathcal V}$, and for every $n\in\Z$
maps $(A^n_\pm,\lambda^n_\pm):\mathcal D^n_\pm\to\R\times\R^m$ of class $C^1$, where
\[
 \mathcal D^n_\pm=\bigl\{(Q,p)\in\tilde{\mathcal Q}\times\mathsf P_{\mathsf C}:\
 nd-s\in[\pm H-2d,\pm H+2d]\bigr\}.
\]
We say that $n$ is \emph{admissible} at $Q$ for the sign $\pm$, $n\in\mathsf N_\pm(Q)$, if
$(Q,p)\in\mathcal D^n_\pm$, and we let $\hat w^n_\pm(Q,p)$ be the point of\/ $\hat{\mathcal S}$
with the coordinates $(Q,\lambda^n_\pm(Q,p))$ \textup{(}$Y$ taken modulo one\textup{)}. It is
required that:
\begin{enumerate}[label=\textup{(b\arabic*)},leftmargin=*]
\item\label{ps-b1} for $(Q,p)\in\mathcal D^n_-$ there are $\tau\in(0,\tau_{\max}]$,
$x\in\T\times\mathsf P$ and $\xi$ with $|\xi|<r_f/C_f$ such that the solution $\tilde z$ of the
system of the chart with $\tilde z(s)=\hat w^n_-(Q,p)$ is defined on $[s-\tau,s]$ and lies
in\/ $\widetilde{\mathcal V}_0$ there \textup{(}modulo $T_d$\textup{)},
$\tilde z(s-\tau)=\mathsf W^u(s-\tau,x,\xi)$, and $\varphi_{t,s-\tau}(x)$ is defined for
$nd\le t\le s-\tau$, with $\varphi_{nd,s-\tau}(x)=(A^n_-(Q,p)\bmod1,\,p)$; symmetrically, for
$(Q,p)\in\mathcal D^n_+$ the solution through $\hat w^n_+(Q,p)$ is defined on $[s,s+\tau]$,
lies in\/ $\widetilde{\mathcal V}_0$, $\tilde z(s+\tau)=\mathsf W^s(s+\tau,x,\xi)$ with
$|\xi|<r_f/C_f$, $\varphi_{t,s+\tau}(x)$ is defined for $s+\tau\le t\le nd$, and
$\varphi_{nd,s+\tau}(x)=(A^n_+(Q,p)\bmod1,\,p)$. The point
$(A^n_\pm(Q,p),p)\in\R\times\mathsf P$ is the \emph{label} of\/ $\hat w^n_\pm(Q,p)$ read at the
index $n$. The images $\mathcal W^-$, $\mathcal W^+\subset\mathcal S$ of the maps
$\hat w^n_-$, respectively $\hat w^n_+$, $n\in\Z$ \textup{(}projected to $\mathcal S$\textup{)},
are embedded $C^1$ submanifolds of dimension $m+1$, with boundary over $\{|z|=r_0\}$, the
\emph{traces} of the unstable and of the stable side;
$\hat{\mathcal W}^\pm\subset\hat{\mathcal S}$ are their lifts;
\item\label{ps-b2} \emph{consistency:} if\/ $(Q,p)\in\mathcal D^n_\pm$, $n+1\in\mathsf N_\pm(Q)$,
and $f(A^n_\pm(Q,p),p)=(A',p')$ is defined with $p'\in\mathsf P_{\mathsf C}$, then
$\lambda^{n+1}_\pm(Q,p')=\lambda^n_\pm(Q,p)$ and $A^{n+1}_\pm(Q,p')=A'$; moreover
$A^{n+1}_\pm(T_dQ,p)=A^n_\pm(Q,p)$, $\lambda^{n+1}_\pm(T_dQ,p)=\lambda^n_\pm(Q,p)$, and, if
$j=1$, $A^n_\pm(Q+e_Y,p)=A^n_\pm(Q,p)+1$, $\lambda^n_\pm(Q+e_Y,p)=\lambda^n_\pm(Q,p)$;
\item\label{ps-b3} \emph{twist of the labels:} $-C_A\le\partial_pA^n_-\le-c_A$ and
$c_A\le\partial_pA^n_+\le C_A$.
\end{enumerate}
\item \emph{The boundary.} If $m-1-j\ge1$: for $|z|=r_0$, all $n_-\in\mathsf N_-(Q)$,
$n_+\in\mathsf N_+(Q)$ and all $p_-,p_+\in\mathsf P_{\mathsf C}$,
$z\cdot\bigl(\lambda^{n_-}_{-,z}(Q,p_-)-\lambda^{n_+}_{+,z}(Q,p_+)\bigr)>0$.
\item \emph{Smallness.} Every $f$-invariant Lipschitz graph $\{p=w(a)\}$ which is
contained in\/ $\fA$ satisfies $\operatorname{Lip}(w)\le\min(\varrho_c,1/(4C_A))$.
\end{enumerate}
The \emph{meeting set} of the passage is $\mathcal W^-\cap\mathcal W^+$, and its lift in the
time is $\tilde\fM=\hat{\mathcal W}^-\cap\hat{\mathcal W}^+$.
\end{definition}

The bound $|\xi|<r_f/C_f$ in \ref{ps-b1} is the one under which \ref{T4r} applies, and
\eqref{eq:ps-H} says that the labels are read at times at which the solution is already
\textup{(}respectively still\textup{)} on a strong fibre
\textup{(}Figure~\ref{fig:passage-time}\textup{)}; both can be achieved by moving the
moment of reading further from the section. The sets $\mathsf N_\pm(Q)$ consist of at least
four consecutive integers, and $\mathsf N_\pm(T_dQ)=\mathsf N_\pm(Q)+1$. Condition (d) holds
when $\epsilon_g$ is small, by Lemma~\ref{lem:ps-slope}. Since an edge of $\fA$ is an
invariant graph contained in $\fA$, (d) gives
$\operatorname{Lip}(e_\pm)\le1/(4C_A)$.

\input{figures/fig-passage-time}

\subsection{The slope of invariant graphs}\label{ss:ps-slope}

\begin{lemma}[slope of invariant graphs]\label{lem:ps-slope}
For every $T\ge1$ there is $\epsilon_T>0$, depending only on $T$, $\mathsf t_\pm$, the
bound $C_{\mathsf h}$ for $|\mathsf h'''|$ of Lemma~\ref{lem:ring-gf}, $\epsilon^0_g$ and
the distance from\/ $\mathsf P''$ to the complement of\/ $\mathsf P'$, such that if\/
$\epsilon_g\le\epsilon_T$, then every $f$-invariant Lipschitz graph $\{p=w(a)\}$ contained in a
ring satisfies $\operatorname{Lip}(w)\le4/(T\mathsf t_-)$. Let $c\in\overline{\mathsf C^\circ}$
and let $U\in\mathcal U_c$ be both a backward and a forward solution of class $c$; then the
graph $\Gamma_c=\{p=w(a)\}$, $w=U'$, of Proposition~\ref{prop:tw-graph} is such a graph and
$|w-c|\le\frac12\operatorname{Lip}(w)$. \textup{(}The proof of Proposition~\ref{prop:tw-graph}
uses only the fact that $U$ is a backward and a forward solution; we use its conclusions for
such $U$ throughout.\textup{)}
\end{lemma}

\begin{proof}
\emph{Linearization.} Let $\Theta_t(a,p)$ be the value at the time $t$ of the solution of the
restricted system with the value $(a,p)$ at the time $0$, and let $\delta_0$ be the distance
from $\mathsf P''$ to $\R\setminus\mathsf P'$. Along a solution $\dot p=-\partial_ag$, so
$|p(t)-p(0)|\le\epsilon_g|t|$, and if $p(0)\in\mathsf P''$ and $\epsilon_g(T+1)<\delta_0$, the
solution exists and stays in $\R\times\mathsf P'$ for $|t|\le T+1$. Its derivative
$M(t)=D\Theta_t(a,p)$ satisfies $\dot M=(B_0+B_1)M$, $M(0)=I$, with
\[
 B_0=\begin{pmatrix}0&\mathsf h''(p(t))\\0&0\end{pmatrix},\qquad
 B_1=\begin{pmatrix}\partial_a\partial_pg&\partial_p^2g\\-\partial_a^2g&-\partial_a\partial_pg
 \end{pmatrix}
\]
at the point of the solution; we use the operator norm of the maximum norm, so that
$|B_0|\le\mathsf t_+$ and $|B_1|\le2\epsilon_g$. Let
$N(t)=\bigl(\begin{smallmatrix}1&\theta(t)\\0&1\end{smallmatrix}\bigr)$,
$\theta(t)=\int_0^t\mathsf h''(p(t'))\,dt'$; then $\dot N=B_0N$. For $\epsilon_g\le1$ we have
$|M(t)|\le e^{(\mathsf t_++2)|t|}$, and $R=M-N$ satisfies $\dot R=B_0R+B_1M$, $R(0)=0$, hence
by Gronwall's inequality $|R(t)|\le2\epsilon_g|t|e^{(2\mathsf t_++2)|t|}$. Moreover
$|\theta(t)-t\mathsf h''(p(0))|\le C_{\mathsf h}\epsilon_gt^2/2$. Hence for $|t|\le T+1$
\begin{equation}\label{eq:ps-lin}
 \Bigl|D\Theta_t(a,p)-\begin{pmatrix}1&t\,\mathsf h''(p)\\0&1\end{pmatrix}\Bigr|\le
 C_2\,\epsilon_g,\qquad
 C_2=2(T+1)e^{(2\mathsf t_++2)(T+1)}+C_{\mathsf h}(T+1)^2 .
\end{equation}

\emph{The slope.} Put $\epsilon_T=\min\bigl(\epsilon^0_g,1,\delta_0/(2T+2),1/(2C_2),
T\mathsf t_-/(2C_2)\bigr)$ and let $\epsilon_g\le\epsilon_T$. Let $\{p=w(a)\}$ be an
$f$-invariant Lipschitz graph in a ring, $N=\lceil T/d\rceil$, so that $T\le Nd\le T+1$, and let
$a_1<a_2$, $z_i=(a_i,w(a_i))$, $\Delta a=a_2-a_1$, $\Delta w=w(a_2)-w(a_1)$. By
Lemma~\ref{lem:tw-regions}\,(b) and \ref{ps-F1} the map induced by $f$ on the graph is an
increasing homeomorphism in the lifted angle, and so are its powers. Since the ring lies in
$\T\times\mathsf P''$, the segment $z_\theta=z_1+\theta(z_2-z_1)$, $0\le\theta\le1$, lies in
$\R\times\mathsf P''$, and $f^{\pm N}=\Theta_{\pm Nd}$ there. Suppose $\Delta w<0$. The first
coordinate of $f^N(z_2)-f^N(z_1)$ is positive and equals
$\int_0^1(\alpha_\theta\,\Delta a+\beta_\theta\,\Delta w)\,d\theta$, where
$(\alpha_\theta,\beta_\theta)$ is the first row of $D\Theta_{Nd}(z_\theta)$. By
\eqref{eq:ps-lin}, $\alpha_\theta\le1+C_2\epsilon_g\le\frac32$ and
$\beta_\theta\ge T\mathsf t_--C_2\epsilon_g\ge\frac12T\mathsf t_->0$, so
$0<\frac32\Delta a-\frac12T\mathsf t_-|\Delta w|$, i.e. $|\Delta w|<3\Delta a/(T\mathsf t_-)$.
If $\Delta w>0$ we use $f^{-N}=\Theta_{-Nd}$, whose first row satisfies
$\alpha_\theta\le\frac32$
and $\beta_\theta\le-\frac12T\mathsf t_-$, with the same conclusion. Hence
$\operatorname{Lip}(w)\le3/(T\mathsf t_-)$, which is less than the bound of the statement.

\emph{The full graph.} By Proposition~\ref{prop:tw-graph} every point of\/ $\Gamma_c$ is a point
$(x_0,w(x_0))$ of a bi-infinite sequence calibrated by $U$, with $p_0=w(x_0)$; by
\ref{ps-F2} it lies in the interior of\/ $\fA$, and $F=f$ there, so $\Gamma_c$ is an $f$-invariant
Lipschitz graph in $\fA$. Since $\int_0^1w=c$ and $w$ is continuous, $w(a_0)=c$ for some $a_0$,
which we may take with $|a-a_0|\le\frac12$ for a given $a$; then
$|w(a)-c|\le\frac12\operatorname{Lip}(w)$.
\end{proof}

\subsection{Bases, labels and the meeting surface}\label{ss:ps-labels}

For $\rho<r_f$ let $K^u_\rho$ \textup{(}$K^s_\rho$\textup{)} be the set of the points
$\mathsf W^u(t,x,\xi)$ \textup{(}$\mathsf W^s(t,x,\xi)$\textup{)} with $(t,x)\in\fA^\sharp$ and
$|\xi|\le\rho$; its image in $\widetilde{\mathcal V}$ is compact. We write $\tilde z_w$ for the
solution of the system of the chart through a point $w\in\widehat{\mathcal V}$, and $s(w)$ for
the time of $w$.

\begin{lemma}[bases and labels]\label{lem:ps-bases}
Let a passage be given.
\begin{enumerate}[label=\textup{(\alph*)},leftmargin=*]
\item For $w\in\hat{\mathcal W}^-$ the point $\Phi^{-\tau_{\max}}(w)$ is defined and lies on
$W^u_{\mathrm{loc}}$, and the map
$\beta_-(w)=\tilde\pi^u(\Phi^{-\tau_{\max}}(w))=(s(w)-\tau_{\max},x(w))$ is of class $C^1$ on
$\hat{\mathcal W}^-$. Let $b_w(t)=\varphi_{t,s(w)-\tau_{\max}}(x(w))$ be the
\emph{base solution} of\/ $w$ \textup{(}Figure~\ref{fig:passage-time}\textup{)}. If\/ $w=\hat w^n_-(Q,p)$, then $b_w(nd)=(A^n_-(Q,p)\bmod1,p)$.
Symmetrically, for $w\in\hat{\mathcal W}^+$, $\beta_+(w)=\tilde\pi^s(\Phi^{\tau_{\max}}(w))$
is of class $C^1$ and determines the labels in the same way.
\item Let $\hat{\mathcal W}^-_{\fA}$ be the set of the points $w\in\hat{\mathcal W}^-$ such that
$b_w(nd)\in\fA$ for some \textup{(}equivalently, for every\textup{)} representation
$w=\hat w^n_-(Q,p)$. For such $w$, $(t,b_w(t))\in\fA^\sharp$ for all $t$, and we put
$\pi_-(w)=b_w(0)\in\fA$. Then $b_w(kd)=f^k(\pi_-(w))$ for all $k\in\Z$, $\pi_-$ is continuous on
$\hat{\mathcal W}^-_{\fA}$, $T_d$ preserves $\hat{\mathcal W}^-_{\fA}$ and
$\pi_-\circ T_d=f^{-1}\circ\pi_-$. The set $\hat{\mathcal W}^-_\circ$ of the points with
$\pi_-(w)\in\Int\fA$ is open in $\hat{\mathcal W}^-$, and $\pi_-$ is of class $C^1$ on it.
Moreover $\tilde z_w$ is defined for all $t\le s(w)$, its image in $\widetilde{\mathcal V}$ lies
in the compact set $\widetilde{\mathcal V}_0\cup K^u_{\rho}$ for some $\rho<r_f$, and
$|\tilde z_w(t)-\imath(t,b_w(t))|\to0$ as $t\to-\infty$. The same holds for the sign $+$, with
$t\to+\infty$ and $K^s_\rho$.
\item On $\hat{\mathcal W}^\pm_\circ$, $\pi_\pm^*\omega=\sigma\,d\mathcal A|_{\hat{\mathcal
W}^\pm}$.
\end{enumerate}
\end{lemma}

\begin{proof}
(a) Let $w=\hat w^n_-(Q,p)$ and let $\tau,x,\xi$ be as in \ref{ps-b1}. By \eqref{eq:ps-H},
$nd\le s-H+2d\le s-\tau_{\max}$, so the restricted solution $b(t)=\varphi_{t,s-\tau}(x)$ is
defined on $[s-\tau_{\max},s-\tau]$. By \ref{T4r} with the time reversed, $\tilde z_w$ is
defined on $[s-\tau_{\max},s-\tau]$ and
$\tilde z_w(t)=\mathsf W^u(t,b(t),\xi(t))$ with $|\xi(t)|\le C_f|\xi|<r_f$. Thus
$\Phi^{-\tau_{\max}}(w)=\tilde z_w(s-\tau_{\max})\in W^u_{\mathrm{loc}}$, and since
$\mathsf W^u$ is an embedding its base is $\imath(s-\tau_{\max},b(s-\tau_{\max}))$. Hence
$\beta_-(w)=(s-\tau_{\max},b(s-\tau_{\max}))$, $b_w=b$, and
$b_w(nd)=\varphi_{nd,s-\tau}(x)=(A^n_-(Q,p)\bmod1,p)$; this holds for every representation of
$w$. The flow map $\Phi^{-\tau_{\max}}$ is of class $C^1$ on an open neighbourhood of
$\hat{\mathcal W}^-$ and maps $\hat{\mathcal W}^-$ into the embedded $C^1$ submanifold
$W^u_{\mathrm{loc}}$; hence its restriction is a $C^1$ map of\/ $\hat{\mathcal W}^-$ into
$W^u_{\mathrm{loc}}$, and $\beta_-$ is of class $C^1$ because $\tilde\pi^u$ is. The sign $+$ is
symmetric.

(b) If $b_w(nd)\in\fA$, then by the invariance of\/ $\fA$ under $f^{\pm1}$ the solution
$b_w$ is defined for all times and $b_w(kd)=f^{k-n}(b_w(nd))\in\fA$, so
$(t,b_w(t))\in\fA^\sharp$
and $b_w(kd)=f^k(b_w(0))$. By (a) the condition does not depend on the representation. The map
$\pi_-(w)=\varphi_{0,s(w)-\tau_{\max}}(x(w))$ is a composition of continuous maps, and it is of
class $C^1$ on the set where $\varphi_{0,s(w)-\tau_{\max}}(x(w))$ is defined, which is open. If
$\pi_-(w)\in\Int\fA$, the same holds for the nearby points of $\hat{\mathcal W}^-$ by
continuity, so $\hat{\mathcal W}^-_\circ$ is open. The flow and $\tilde\pi^u$ commute with
$T_d$, so $\beta_-(T_dw)=T_d\beta_-(w)$, $b_{T_dw}(t)=b_w(t-d)$, and
$\pi_-(T_dw)=b_w(-d)=f^{-1}(\pi_-(w))$; by \ref{ps-b2}, $T_d\hat{\mathcal W}^-=\hat{\mathcal W}^-$.
Finally, with $\tau,\xi$ as in (a) and the base solution defined for all times, \ref{T4r}
gives $\tilde z_w(t)=\mathsf W^u(t,b_w(t),\xi(t))$ for all $t\le s-\tau$ with
$|\xi(t)|\le\rho:=C_f|\xi|<r_f$ and $|\xi(t)|\to0$; together with \ref{ps-b1} this gives the
assertion on the image, and
$|\tilde z_w(t)-\imath(t,b_w(t))|\le\sup|\partial_\xi\mathsf W^u|\,|\xi(t)|\to0$, the supremum
being taken over the compact set of the parameters of $K^u_\rho$.

(c) Let $P(y)=\Phi^{-s(y)}(y)$ be the projection along the flow onto the slice $s=0$, and
$\imath_0=\imath(0,\cdot)$. For a tangent vector $v$ at $y$,
$dP(v)=D\Phi^{-s(y)}v-ds(v)\,\mathcal X(P(y))$, hence $P^*d\mathcal A=d\mathcal A$ by (i). By
(iv), $\imath_0(\pi_-(w))=P(\imath(\beta_-(w)))$. By \ref{T1r} restricted to the slice $s=0$,
where $\imath_0$ is of class $C^k$, $\imath_0^*d\mathcal A=\sigma\omega$; and
$\imath^*d\mathcal A=\sigma\hat\varpi$ with $\hat\varpi=d(p\,da-\widehat{\mathcal H}\,ds)$,
as in
the proof of Proposition~\ref{prop:ring-sides}. The point $\Phi^{-\tau_{\max}}(w)$ is the
image under the flow, in the negative time, of the point
$\tilde z_w(s-\tau)=\mathsf W^u(s-\tau,x,\xi)$ of \ref{ps-b1} with $|\xi|<r_f/C_f$, whose
base lies in the suspension; so Proposition~\ref{prop:ring-sides} gives
$(\tilde\pi^u)^*(\sigma\hat\varpi)=d\mathcal A|_{W^u_{\mathrm{loc}}}$ there. Hence on
$\hat{\mathcal W}^-_\circ$
\[
 \sigma\,\pi_-^*\omega=\pi_-^*\imath_0^*d\mathcal A=\beta_-^*\imath^*P^*d\mathcal A
 =\beta_-^*(\sigma\hat\varpi)=(\Phi^{-\tau_{\max}})^*\bigl((\tilde\pi^u)^*\sigma\hat\varpi\bigr)
 =(\Phi^{-\tau_{\max}})^*d\mathcal A=d\mathcal A ,
\]
restricted to $\hat{\mathcal W}^-$; multiply by $\sigma$. The sign $+$ is the same.
\end{proof}

The \emph{labels} of a point $w\in\tilde\fM$ are $\pi_-(w)$ and $\pi_+(w)$ \textup{(}read at the
index $0$\textup{)}, defined when $w\in\hat{\mathcal W}^-_{\fA}\cap\hat{\mathcal W}^+_{\fA}$; by
(b) the labels read at an index $n$ are $f^n\circ\pi_\pm$. Let $\tilde\fM^\circ$ be the set of the points of
$\tilde\fM\cap\hat{\mathcal W}^-_\circ\cap\hat{\mathcal W}^+_\circ$ with\/ $|z|<r_0$: the part
of the lifted meeting set with both labels in the interior of the ring, without the points
over the boundary of the ball. The first exclusion
hypothesis for a passage is:
\begin{enumerate}[label=\textup{(M\arabic*)},leftmargin=*]
\item\label{M1} at every point of the meeting set whose two labels lie in the interior of\/
$\fA$, the manifolds $\mathcal W^-$ and $\mathcal W^+$ are transverse in $\mathcal S$.
\end{enumerate}

\begin{lemma}[the meeting surface]\label{lem:ps-surface}
Assume \ref{M1}. Then $\tilde\fM^\circ$ is an embedded $C^1$ surface in $\hat{\mathcal S}$,
invariant under $T_d$, and $(\tilde\fM^\circ,\pi_-,\pi_+)$ is a meeting surface over the ring in
the sense of Section~\ref{ss:wd-meetings}, with $\mathcal D_f=\Int\fA$ and the step $f$;
moreover $\pi_\pm\circ T_d=f^{-1}\circ\pi_\pm$.
\end{lemma}

\begin{proof}
By Lemma~\ref{lem:ps-bases}\,(b), $\tilde\fM^\circ$ is an open subset of\/ $\tilde\fM$. Let
$w\in\tilde\fM^\circ$; it is an interior point of the manifold with boundary
$\hat{\mathcal S}$. Since $\hat{\mathcal W}^\pm$ are embedded $C^1$ submanifolds of
dimension $m+1$ of the $2m$-dimensional manifold $\hat{\mathcal S}$, there are a
neighbourhood $\mathcal U$ of $w$ and $C^1$ submersions $G_\pm:\mathcal U\to\R^{m-1}$ with
$\hat{\mathcal W}^\pm\cap\mathcal U=G_\pm^{-1}(0)$. By \ref{M1},
$\ker dG_-+\ker dG_+=T_w\hat{\mathcal S}$, i.e. $(G_-,G_+)$ is a submersion onto $\R^{2m-2}$ at
$w$, hence near $w$, and $\tilde\fM\cap\mathcal U'=(G_-,G_+)^{-1}(0)$ is an embedded $C^1$
surface for a smaller neighbourhood $\mathcal U'$. As a subspace of a manifold,
$\tilde\fM^\circ$ is Hausdorff and second countable. The maps $\pi_\pm$ are of class $C^1$ on
it with values in $\Int\fA$, and $\pi_+^*\omega=\sigma\,d\mathcal
A|_{\tilde\fM^\circ}=\pi_-^*\omega$
by Lemma~\ref{lem:ps-bases}\,(c). By \ref{ps-F1}, $f$ is a $C^1$ diffeomorphism of $\Int\fA$
onto itself with $f^*\omega=\omega$. The invariance under $T_d$ and the last identity are
Lemma~\ref{lem:ps-bases}\,(b).
\end{proof}

The remaining exclusion hypotheses for a passage are \ref{M2}--\ref{M4}, \ref{K1}, \ref{K2}
of Section~\ref{sec:words} for the meeting surface $(\tilde\fM^\circ,\pi_-,\pi_+)$, with $f$
the step on $\Int\fA$, where \ref{M4}, \ref{K1} and \ref{K2} are understood locally in the
sense of Section~\ref{ss:wd-meetings}, with respect to the cover of\/ $\tilde\fM^\circ$ by
the open sets
\[
 \tilde\fM^\circ\cap\{s_1<s<s_1+d\},\qquad s_1\in\R .
\]
Thus \ref{M4} is required for the pairs of points of the singular set whose times differ
by less than $d$, and \ref{K1}, \ref{K2} for the branches of the regular charts on which
the time varies by less than $d$. The restriction is necessary: the surface is invariant
under $T_d$ and $\pi_\pm\circ T_d=f^{-1}\circ\pi_\pm$, so that a point and its image under
$T_d$ are two points of the lifted surface which represent one meeting, with the labels
read at two consecutive indices. By Remark~\ref{rem:wd-reading}, the hypotheses \ref{K1},
\ref{K2} for the sets with $0\le s_1<d$ imply them for all $s_1$, and the same holds for
\ref{M4} on the minimal set of an invariant graph, which is the form used below.

\subsection{Label actions}\label{ss:ps-action}

\begin{lemma}[first variation]\label{lem:ps-variation}
Let $E$ be an open subset of a Euclidean space, $t_0<t_1$ functions of class $C^1$ on $E$,
and
$\hat w_1:E\to\widehat{\mathcal V}$ a $C^1$ map such that $s(\hat w_1(e))=t_1(e)$ and
$\tilde z_e(t)=\Phi^{t-t_1(e)}(\hat w_1(e))$ is defined for $t_0(e)\le t\le t_1(e)$. Let
$\hat w_0(e)=\tilde z_e(t_0(e))$ and
$I(e)=\int_{t_0(e)}^{t_1(e)}\mathfrak h(\tilde z_e(t))\,dt$, the integral of\/ $\mathcal A$
along
$\tilde z_e$. Then $I$ is of class $C^1$ and $dI=\hat w_1^*\mathcal A-\hat w_0^*\mathcal A$.
\end{lemma}

\begin{proof}
Let $\Psi(e,u)=\Phi^{(u-1)(t_1-t_0)}(\hat w_1(e))$, $0\le u\le1$; it is of class $C^1$,
$\Psi(e,1)=\hat w_1(e)$, $\Psi(e,0)=\hat w_0(e)$, and
$\partial_u\Psi=(t_1-t_0)\,\mathcal X\circ\Psi$, which is of class $C^1$ in $e$ since
$\mathcal X$ is of class $C^1$ in all the variables, the time included
\textup{(}convention~(i)\textup{)}; this is used because the time coordinate of\/
$\Psi(e,u)$ varies with $e$ when $t_0$ or $t_1$ does. By the theorem on mixed partial
derivatives
\cite[Theorem~9.41]{Rudin76}, $\partial_u\partial_e\Psi$ exists and equals
$\partial_e\partial_u\Psi$. We have $I(e)=\int_0^1\mathcal A(\partial_u\Psi)\,du$, with a
$C^1$ integrand. In local coordinates, $\mathcal A=\sum a_i\,dx^i$,
\[
 \partial_e\bigl(\mathcal A(\partial_u\Psi)\bigr)-\partial_u\bigl(\mathcal
A(\partial_e\Psi)\bigr)
 =\sum_{i,l}(\partial_la_i-\partial_ia_l)(\Psi)\,\partial_e\Psi^l\,\partial_u\Psi^i
 =d\mathcal A(\partial_e\Psi,\partial_u\Psi)=0,
\]
because $\partial_u\Psi$ is a multiple of $\mathcal X$. Integrating over $u\in[0,1]$ (the
identity is local, so finitely many coordinate charts suffice) gives
$\partial_eI=\mathcal A(\partial_e\Psi(e,1))-\mathcal A(\partial_e\Psi(e,0))$, which is the
assertion.
\end{proof}

For a sign $\pm$ and $n\in\Z$ let $\Omega^n_\pm\subset\mathcal D^n_\pm$ be the set of the
$(Q,p)$ whose label $(A^n_\pm(Q,p),p)$ lies in $\Int\fA$; it is relatively open, and for
$(Q,p)\in\Omega^n_\pm$ the point $\hat w^n_\pm(Q,p)$ lies in $\hat{\mathcal W}^\pm_\circ$. For
$(Q,p)\in\Omega^n_\pm$ let $\tilde z$ be the solution through $\hat w=\hat w^n_\pm(Q,p)$ and
$\tilde z_0(t)=\imath(t,b_{\hat w}(t))$ the image of its base solution. For $T<s$ and $T'>s$ put
\[
 I^n_-(Q,p;T)=\int_{\tilde z|[T,s]}\mathcal A-\int_{\tilde z_0|[T,nd]}\mathcal A,\qquad
 I^n_+(Q,p;T')=\int_{\tilde z_0|[nd,T']}\mathcal A-\int_{\tilde z|[s,T']}\mathcal A .
\]

\begin{lemma}[label actions]\label{lem:ps-action}
For a passage the limits $I^n_-(Q,p)=\lim_{T\to-\infty}I^n_-(Q,p;T)$ and
$I^n_+(Q,p)=\lim_{T'\to+\infty}I^n_+(Q,p;T')$ exist, uniformly on compact subsets of\/
$\Omega^n_\pm$, and the functions
\begin{equation}\label{eq:ps-S}
 S^n_\pm(Q,p)=\sigma\Bigl[I^n_\pm(Q,p)+\mathfrak G\bigl(nd,A^n_\pm(Q,p),p\bigr)\Bigr]
 -R_{\mathcal S}(\hat w^n_\pm(Q,p))-b_s\,s-b_Y\,Y
\end{equation}
are of class $C^1$ on $\Omega^n_\pm$ and satisfy:
\begin{enumerate}[label=\textup{(\roman*)},leftmargin=*]
\item $dS^n_\pm=\lambda^n_\pm\cdot dQ-p\,dA^n_\pm$ \textup{(}differential in $(Q,p)$, $n$
fixed\textup{)};
\item in the situation of\/ \ref{ps-b2}, if\/ $(Q,p)\in\Omega^n_\pm$, then
$(Q,p')\in\Omega^{n+1}_\pm$
and $S^{n+1}_\pm(Q,p')-S^n_\pm(Q,p)=-L\bigl(A^n_\pm(Q,p),A^{n+1}_\pm(Q,p')\bigr)$;
\item $S^{n+1}_\pm(T_dQ,p)=S^n_\pm(Q,p)-b_sd$ and, if $j=1$,
$S^n_\pm(Q+e_Y,p)=S^n_\pm(Q,p)-b_Y$; the constants are the same for the two signs.
\end{enumerate}
\end{lemma}

\begin{proof}
We treat the sign $-$; the sign $+$ is the same with the time reversed and with the
orientation of both integrals reversed, which leads to the same formulas.

\emph{Uniform estimates.} Let $K\subset\Omega^n_-$ be compact, $T_0=(1+\ln\max(C_f,1))/\mu_f$
and $t_K=\min_Ks-\tau_{\max}-T_0$. Let $(Q,p)\in K$ and $\tau,x,\xi$ be as in \ref{ps-b1}, so
$\tilde z(s-\tau)=\mathsf W^u(s-\tau,b(s-\tau),\xi)$, $b=b_{\hat w}$ being defined for all
times. By \ref{T4r}, $\tilde z(t)=\mathsf W^u(t,b(t),\xi(t))$ for $t\le s-\tau$ with
$|\xi(t)|\le C_f|\xi|e^{-\mu_f(s-\tau-t)}$; since $s-\tau-t_K\ge T_0$,
$|\xi(t_K)|\le e^{-1}|\xi|\le\rho_0:=e^{-1}r_f/C_f$. Let
$(x_K,\xi_K)=(x_K(Q,p),\xi_K(Q,p))$ be defined by $\tilde z(t_K)=\mathsf W^u(t_K,x_K,\xi_K)$;
then $x_K=b(t_K)$, and $(x_K,\xi_K)$ is a $C^1$ function of\/ $(Q,p)$: the point
$\tilde z(t_K)=\Phi^{t_K-s}(\hat w^n_-(Q,p))$ depends in a $C^1$ way on $(Q,p)$ and lies on the
image of the embedding $\mathsf W^u(t_K,\cdot)$ of the slice. Let $C_K$ bound the first
derivatives of $(x_K,\xi_K)$ on $K$. Applying \ref{T4r} once more with the initial time
$t_K$, we get for $t\le t_K$ and $\theta=t_K-t$:
\[
 |\xi(t)|\le e^{-1}r_fe^{-\mu_f\theta},\quad
 |\partial(\tilde z(t)-\tilde z_0(t))|\le C_KC_fe^{-\frac34\mu_f\theta},\quad
 |\partial\tilde z_0(t)|\le C_KC_fe^{\frac18\mu_f\theta},
\]
where $\partial$ is the derivative in a unit direction of $(Q,p)$. All the points
$\tilde z(t)$, $\tilde z_0(t)$, $t\le t_K$, and the curves
$r\mapsto\mathsf W^u(t,b(t),r\xi(t))$, $0\le r\le1$, joining them lie in $K^u_{r_f/e}$. Let $C$
bound on this set the coefficients of $\vartheta$ and $\mathfrak h$ and their first derivatives,
and $|\partial_\xi\mathsf W^u|$ on its parameter set. Integrating along these curves,
\[
 |\tilde z(t)-\tilde z_0(t)|+|\mathfrak h(\tilde z(t))-\mathfrak h(\tilde z_0(t))|
 +|\vartheta_{\tilde z(t)}-\vartheta_{\tilde z_0(t)}|\le C'e^{-\mu_f\theta},
\]
with $C'$ depending on $C$ and $r_f$ only.

\emph{Convergence.} For $T\le t_K$ with $T<nd$,
$\partial_TI^n_-(Q,p;T)=-\mathfrak h(\tilde z(T))+\mathfrak h(\tilde z_0(T))$, whose absolute
value is
at most $C'e^{-\mu_f(t_K-T)}$. Hence $I^n_-(Q,p;T)$ converges uniformly on $K$ as
$T\to-\infty$. By Lemma~\ref{lem:ps-variation}, applied to $\tilde z$ on $[T,s]$ (end point
$\hat w^n_-(Q,p)$, fixed initial time $T$) and to $\tilde z_0$ on $[T,nd]$ (end point
$\imath(nd,A^n_-(Q,p),p)$), at the points of\/ $K\cap\Int\mathcal D^n_-$
\[
 dI^n_-(\cdot;T)=(\hat w^n_-)^*\mathcal A-\imath(nd,A^n_-,p)^*\mathcal A-\mathcal E_T,
 \qquad \mathcal E_T=\mathcal A(\partial\tilde z(T))-\mathcal A(\partial\tilde z_0(T)) .
\]
The vectors $\partial\tilde z(T)$, $\partial\tilde z_0(T)$ have no component along $s$, so
$\mathcal E_T=\vartheta_{\tilde z(T)}(\partial\tilde z(T))-\vartheta_{\tilde
z_0(T)}(\partial\tilde z_0(T))$
and
\[
 |\mathcal E_T|\le|\vartheta_{\tilde z}-\vartheta_{\tilde z_0}|\bigl(|\partial\tilde z_0|
 +|\partial(\tilde z-\tilde z_0)|\bigr)+C|\partial(\tilde z-\tilde z_0)|
 \le C''\bigl(e^{-\frac78\mu_f\theta}+e^{-\frac34\mu_f\theta}\bigr)
\]
with $\theta=t_K-T$. Thus the differentials converge uniformly on
$K\cap\Int\mathcal D^n_-$.
By the theorem on uniform convergence of derivatives \cite[Theorem~7.17]{Rudin76}, applied on
segments, $I^n_-$ is continuous on $\Omega^n_-$, of class $C^1$ on
$\Omega^n_-\cap\Int\mathcal D^n_-$, its differential extends continuously to $\Omega^n_-$, and
\[
 dI^n_-=(\hat w^n_-)^*\mathcal A-\imath(nd,A^n_-,p)^*\mathcal A .
\]

\emph{The differential.} By \eqref{eq:ps-section},
$\sigma(\hat w^n_-)^*\mathcal A=\lambda^n_-\cdot dQ+b_s\,ds+b_Y\,dY+d(R_{\mathcal S}\circ\hat
w^n_-)$.
By \ref{T1r}, since the time $nd$ is fixed,
$\imath(nd,A^n_-,p)^*\mathcal A=\sigma p\,dA^n_-+d\,\mathfrak G(nd,A^n_-,p)$. Hence
\[
 \sigma\,dI^n_-=\lambda^n_-\cdot dQ+b_s\,ds+b_Y\,dY+d(R_{\mathcal S}\circ\hat w^n_-)
 -p\,dA^n_--\sigma\,d\,\mathfrak G(nd,A^n_-,p),
\]
and \eqref{eq:ps-S} gives (i).

\emph{Change of the index.} In the situation of \ref{ps-b2} the points $\hat w^{n+1}_-(Q,p')$
and $\hat w^n_-(Q,p)$ coincide, and by Lemma~\ref{lem:ps-bases}\,(a) they have the same base
solution $b$, with $b(nd)=(A^n_-(Q,p),p)$ and $b((n+1)d)=(A',p')$ modulo one; the label at
$n+1$ lies in $\Int\fA$ by \ref{ps-F1}. Hence
$I^{n+1}_-(Q,p')-I^n_-(Q,p)=-\int_{\tilde z_0|[nd,(n+1)d]}\mathcal A$, and by \ref{T1r} and
\ref{ps-F1} this equals
$-\sigma L(A^n_-(Q,p),A')-\mathfrak G((n+1)d,A',p')+\mathfrak G(nd,A^n_-(Q,p),p)$; the
lifted
angles are those of the lift of $f$, which is the continuous lift along the solution. Since
$R_{\mathcal S}$, $s$, $Y$ are the same for the two points, (ii) follows from \eqref{eq:ps-S}.

\emph{Translations.} By \ref{ps-b2} the point $\hat w^{n+1}_-(T_dQ,p)$ is $T_d\hat w^n_-(Q,p)$;
its solution and its base solution are the translates by $T_d$ of those of\/
$\hat w^n_-(Q,p)$, and $T_d^*\mathcal A=\mathcal A$, so
$I^{n+1}_-(T_dQ,p;T)=I^n_-(Q,p;T-d)$ and the limits coincide. The two points have the same
projection to $\mathcal S$, so the same value of $R_{\mathcal S}$, and $\mathfrak G$ is periodic
in the time; the term $-b_ss$ changes by $-b_sd$. If $j=1$, $\hat w^n_-(Q+e_Y,p)$ is the same
point of\/ $\hat{\mathcal S}$ with the same solutions, so $I^n_-$ does not change, $\mathfrak
G$ is
periodic in the angle, and the term $-b_YY$ changes by $-b_Y$. This gives (iii), with
constants which do not depend on the sign.
\end{proof}

\begin{remark}[the domain of the label actions]\label{rem:ps-domain}
The label actions are defined only for the labels in the interior of the ring. For other
labels the base solution may leave the domain of the restricted system in the past
\textup{(}respectively future\textup{)}, and the limits need not exist. This is sufficient for
the rest of the section: all the extremizations below are over subintervals of the
intervals $\mathsf I^n_\pm(Q)$ defined next, which consist of momenta whose labels lie in
$\Int\fA$. For $(Q,p)\in\mathcal D^n_\pm$ the set
$\mathsf I^n_\pm(Q)=\{p\in\mathsf P_{\mathsf C}:(Q,p)\in\Omega^n_\pm\}$ is an open interval
\textup{(}Figure~\ref{fig:label-curves}\textup{)}: the
functions
$p\mapsto p-e_\pm(A^n_\pm(Q,p))$ are strictly increasing, since by \ref{ps-b3} and (d) their
difference quotients are at least $1-C_A/(4C_A)=\frac34$.
\end{remark}

\input{figures/fig-label-curves}

\subsection{Meetings at the minima}\label{ss:ps-meetings}

For a class $u$, a function $U\in\mathcal U_u$ and $(Q,p)\in\Omega^n_\pm$ we put
\[
 H^n_\pm[U](Q,p)=S^n_\pm(Q,p)+U\bigl(A^n_\pm(Q,p)\bigr)-n\,\aM(u).
\]

\begin{proposition}[meetings at the minima]\label{prop:ps-meetings}
Let a passage for\/ $\mathsf C$ be given, let $c\in\mathsf C$, and let $U\in\mathcal U_c$ be
both a backward and a forward solution of class $c$ \textup{(}for instance $U=U^-_c=U^+_c$ if
the solutions are unique near $c$ and $D_c\equiv0$, Lemma~\ref{lem:tw-barrier}\textup{)}. Let
$\Gamma_c=\{p=w(a)\}$, $w=U'$, be the graph of Proposition~\ref{prop:tw-graph}
\textup{(}see Lemma~\ref{lem:ps-slope}\textup{)}; it lies in $\Int\fA$.
\begin{enumerate}[label=\textup{(\alph*)},leftmargin=*]
\item For every $Q\in\tilde{\mathcal Q}$ and $n\in\mathsf N_\pm(Q)$ the equation
$p=w(A^n_\pm(Q,p))$ has exactly one solution $p^n_\pm(Q)\in\mathsf P_{\mathsf C}$; it lies in
$[c-\frac12\varrho_c,c+\frac12\varrho_c]$ and in $\mathsf I^n_\pm(Q)$, and it is a Lipschitz function
of\/ $Q$ for fixed $n$. It is the unique minimum point of\/ $H^n_-[U](Q,\cdot)$ on $\mathsf I^n_-(Q)$,
respectively the unique maximum point of\/ $H^n_+[U](Q,\cdot)$ on $\mathsf I^n_+(Q)$; more precisely,
for $q\in \mathsf I^n_\pm(Q)$,
\begin{equation}\label{eq:ps-quad}
 \pm\Bigl(H^n_\pm[U](Q,q)-H^n_\pm[U]\bigl(Q,p^n_\pm(Q)\bigr)\Bigr)\le
 -\tfrac38\,c_A\bigl(q-p^n_\pm(Q)\bigr)^2 .
\end{equation}
\item The numbers $h_-(Q)=\min_qH^n_-[U](Q,q)$, $n\in\mathsf N_-(Q)$, and
$h_+(Q)=\max_qH^n_+[U](Q,q)$, $n\in\mathsf N_+(Q)$ \textup{(}extrema over
$\mathsf I^n_\pm(Q)$\textup{)},
do not depend on the admissible index $n$. The function $D=h_--h_+$ is invariant under $T_d$
and under
$Q\mapsto Q+e_Y$, so it is a function on $\mathcal Q$; it is of class $C^1$ and
\[
 dD=\bigl(\lambda^{n_-}_-\bigl(Q,p^{n_-}_-(Q)\bigr)-\lambda^{n_+}_+\bigl(Q,p^{n_+}_+(Q)\bigr)\bigr)
 \cdot dQ\qquad\bigl(n_\pm\in\mathsf N_\pm(Q)\bigr).
\]
\item The set $Z$ of the points of absolute minimum of\/ $D$ is a nonempty compact subset of\/
$\mathcal Q$ which does not meet $\{|z|=r_0\}$. For $Q\in Z$ the point
$\mathfrak m(Q)=\hat w^n_-(Q,p^n_-(Q))$ \textup{(}projected to $\mathcal S$\textup{)} does not
depend on
$n\in\mathsf N_-(Q)$ nor on the lift of\/ $Q$, it equals $\hat w^{n'}_+(Q,p^{n'}_+(Q))$ for
$n'\in\mathsf N_+(Q)$, so it belongs to the meeting set, and both its labels lie on
$\Gamma_c$. The map $Q\mapsto\mathfrak m(Q)$ is continuous and injective, and its lift to the lift
$\hat Z\subset\hat{\mathcal Q}$ of\/ $Z$ in the time takes values in $\tilde\fM^\circ$.
\end{enumerate}
\end{proposition}

The traces over a point of the configuration space, the function $D$ and the set $Z$ are
shown in Figure~\ref{fig:traces}.

\input{figures/fig-traces}

\begin{proof}
By Lemma~\ref{lem:ps-slope}, $\Gamma_c$ is an $f$-invariant Lipschitz graph in $\Int\fA$, so by
(d) $\Lambda_w:=\operatorname{Lip}(w)\le\min(\varrho_c,1/(4C_A))$, and
$|w-c|\le\frac12\Lambda_w\le\frac12\varrho_c$. By Proposition~\ref{prop:tw-graph}, $U$ is of
class $C^1$ with $U'=w$, and every point $(x_0,w(x_0))$ of the lifted graph is the point of
index $0$ of the $F$-orbit $(x_i,w(x_i))$, whose projection $(x_i)$ is calibrated by $U$
\textup{(}Proposition~\ref{prop:tw-order}\,(a)\textup{)}; by \ref{ps-F1}, $F=f$ along it. Hence
\begin{equation}\label{eq:ps-calgraph}
 f(a,w(a))=(a',w(a'))\ \Longrightarrow\ U(a')-U(a)=L(a,a')+\aM(c).
\end{equation}

(a) We treat the sign $-$. Let $\phi(q)=q-w(A^n_-(Q,q))$, $q\in\mathsf P_{\mathsf C}$. By
\ref{ps-b3}, for $q_1<q_2$,
$\phi(q_2)-\phi(q_1)\ge(q_2-q_1)-\Lambda_wC_A(q_2-q_1)\ge\frac34(q_2-q_1)$. Since
$w\in[c-\frac12\varrho_c,c+\frac12\varrho_c]$, we have $\phi(q)<0$ for
$q<c-\frac12\varrho_c$ and $\phi(q)>0$ for $q>c+\frac12\varrho_c$, and both kinds of values of
$q$ occur in $\mathsf P_{\mathsf C}$, because $c\in[c_1,c_2]$. So the continuous increasing
function $\phi$ has exactly one zero $p^n_-(Q)$, and it lies in
$[c-\frac12\varrho_c,c+\frac12\varrho_c]$.
Its label $(A^n_-(Q,p^n_-),w(A^n_-(Q,p^n_-)))$ lies on $\Gamma_c\subset\Int\fA$, so
$p^n_-(Q)\in \mathsf I^n_-(Q)$. For fixed $n$ the set of the admissible $Q$ is convex; by
\ref{ps-b2} the derivative $\partial_QA^n_-$ is periodic in $Y$, so it is bounded, by $C_Q$ say,
on the set of the $(Q,q)\in\mathcal D^n_-$ with $|q-c|\le\frac12\varrho_c$. If $Q,Q'$ are
admissible, $p=p^n_-(Q)$, $p'=p^n_-(Q')$ and $\phi_Q,\phi_{Q'}$ are the corresponding functions,
then $\frac34|p'-p|\le|\phi_{Q'}(p')-\phi_{Q'}(p)|=|\phi_Q(p)-\phi_{Q'}(p)|\le\Lambda_wC_Q|Q'-Q|$,
so $p^n_-$ is Lipschitz. On the interval $\mathsf I^n_-(Q)$
\textup{(}Remark~\ref{rem:ps-domain}\textup{)}
the function $\chi=H^n_-[U](Q,\cdot)$ is of class $C^1$, and by Lemma~\ref{lem:ps-action}\,(i)
\[
 \chi'(q)=-q\,\partial_pA^n_-+w(A^n_-)\,\partial_pA^n_-=\phi(q)\,|\partial_pA^n_-(Q,q)| .
\]
Since $|\partial_pA^n_-|\ge c_A$ and $\phi(q)\ge\frac34(q-p^n_-)$ for $q\ge p^n_-$,
$\phi(q)\le-\frac34(p^n_--q)$ for $q\le p^n_-$, integration from $p^n_-$ to $q$ gives
$\chi(q)-\chi(p^n_-)\ge\frac38c_A(q-p^n_-)^2$. For the sign $+$, $\partial_pA^n_+\ge c_A$ and
$\partial_qH^n_+[U](Q,q)=-\phi_+(q)\,\partial_pA^n_+(Q,q)$ with $\phi_+(q)=q-w(A^n_+(Q,q))$,
which is increasing in the same way; this gives the maximum and \eqref{eq:ps-quad}.

(b) Let $n,n+1\in\mathsf N_-(Q)$, $p=p^n_-(Q)$, $A=A^n_-(Q,p)$ and $(A',p')=f(A,p)$. Since
$\Gamma_c$ is invariant, $p'=w(A')\in\mathsf P_{\mathsf C}$, so by \ref{ps-b2}
$A^{n+1}_-(Q,p')=A'$ and $p'$ solves the equation of (a) for $n+1$: $p'=p^{n+1}_-(Q)$. By
Lemma~\ref{lem:ps-action}\,(ii) and \eqref{eq:ps-calgraph},
\[
 H^{n+1}_-[U](Q,p')-H^n_-[U](Q,p)=-L(A,A')+U(A')-U(A)-\aM(c)=0 .
\]
Since the sets $\mathsf N_-(Q)$ consist of consecutive integers, $h_-(Q)$ does not depend on
$n$. The sign $+$ is the same. By \ref{ps-b2} the labels at $(T_dQ,n+1)$ and at $(Q,n)$
coincide, so $\mathsf I^{n+1}_\pm(T_dQ)=\mathsf I^n_\pm(Q)$, and by Lemma~\ref{lem:ps-action}\,(iii)
$H^{n+1}_\pm[U](T_dQ,q)=H^n_\pm[U](Q,q)-b_sd-\aM(c)$; thus $h_\pm(T_dQ)=h_\pm(Q)
-b_sd-\aM(c)$ for both signs, and $D(T_dQ)=D(Q)$. If $j=1$, the labels at $Q+e_Y$
are those at $Q$ translated by $(1,0)$, $\mathsf I^n_\pm(Q+e_Y)=\mathsf I^n_\pm(Q)$, and since
$U(a+1)=U(a)+c$, $H^n_\pm[U](Q+e_Y,q)=H^n_\pm[U](Q,q)-b_Y+c$; again $D$ is invariant.

To differentiate, fix $Q$ and $n\in\mathsf N_-(Q)$ with $nd-s\in[-H-d,-H+d]$, so that $n$ is
admissible near $Q$; write $p(Q')=p^n_-(Q')$ and $\chi(Q',q)=H^n_-[U](Q',q)$. By
Lemma~\ref{lem:ps-action}\,(i) and $U'=w$,
$\partial_Q\chi(Q',q)=\lambda^n_-(Q',q)+(w(A^n_-(Q',q))-q)\,\partial_QA^n_-(Q',q)$, which equals
$\lambda^n_-(Q',p(Q'))$ at $q=p(Q')$. Since $\Omega^n_-$ is relatively open and $p$ is
continuous, $(Q',p(Q))$ and $(Q,p(Q'))$ lie in $\Omega^n_-$ for $Q'$ near $Q$, and
\[
 \chi(Q',p(Q'))-\chi(Q,p(Q'))\le h_-(Q')-h_-(Q)\le \chi(Q',p(Q))-\chi(Q,p(Q)) .
\]
By the mean value theorem both bounds equal
$\partial_Q\chi(Q,p(Q))(Q'-Q)+o(|Q'-Q|)$, by the continuity of\/ $\partial_Q\chi$ and of $p$. Hence
$h_-$ is differentiable with $dh_-=\lambda^n_-(Q,p^n_-(Q))\cdot dQ$, which is continuous; at
the points with $|z|=r_0$ the same argument gives the one-sided derivatives, which is the
meaning of (iii) of the conventions. The same holds for $h_+$, and this gives $dD$.

(c) $D$ is continuous on the compact set $\mathcal Q$, so $Z$ is nonempty and compact. Let
$|z|=r_0$ \textup{(}if $m-1-j\ge1$\textup{)} and $Q_\theta=(s,Y,(1-\theta)z)$. By (b) and
(c) of Definition~\ref{def:ps-passage},
$\frac d{d\theta}D(Q_\theta)=-z\cdot(\lambda_{-,z}-\lambda_{+,z})$ at the roots, which is
negative at $\theta=0$ and hence for small $\theta>0$; so $D(Q_\theta)<D(Q)$ and $Q\notin Z$.
At a point $Q\in Z$ the coordinates $s,Y$ are periodic and $z$ is interior, so $dD(Q)=0$ \textup{(}Figure~\ref{fig:traces}\textup{)}, i.e.
$\lambda^n_-(Q,p^n_-(Q))=\lambda^{n'}_+(Q,p^{n'}_+(Q))$ \textup{(}all components, including
$\lambda_s$\textup{)}; the two points of\/ $\mathcal S$ with these coordinates coincide, and
$\mathfrak m(Q)$ lies in $\mathcal W^-\cap\mathcal W^+$. By the proof of (b) and \ref{ps-b2},
$\lambda^{n+1}_-(Q,p^{n+1}_-(Q))=\lambda^n_-(Q,p^n_-(Q))$, and since
$p^{n+1}_-(T_dQ)=p^n_-(Q)$ and $p^n_-(Q+e_Y)=p^n_-(Q)$, $\mathfrak m(Q)$ does not depend on the
choices.
Its labels $(A^n_\pm(Q,p^n_\pm),p^n_\pm)$ lie on $\Gamma_c$. Locally
$\mathfrak m(Q)=(Q,\lambda^n_-(Q,p^n_-(Q)))$ with a fixed $n$, which is continuous, and $Q$ is a
coordinate on $\mathcal S$, so $\mathfrak m$ is injective. The same holds in the lifted time, and the
lifted points have labels on $\Gamma_c\subset\Int\fA$ and coordinates with\/ $|z|<r_0$, i.e.
they lie in $\tilde\fM^\circ$.
\end{proof}

\subsection{The strict gap}\label{ss:ps-gap}

\begin{lemma}[asymptotic orbits]\label{lem:ps-asym}
Let $\mathfrak o\subset\fA$ be a periodic orbit of $f$ as in Lemma~\ref{lem:ring-action} with
the cycle $\gamma\subset\Reg$, and let $\zeta$ be a point of its lift. Let $\tilde z(t)$,
$t\ge t_0$, be a solution of the system of the chart whose image in $\widetilde{\mathcal V}$
lies
in a compact set, and suppose that there are a solution $b$ of the restricted system with
$(t,b(t))\in\fA^\sharp$ for all $t$ and an integer $k_0$ such that
$\dist(b(kd),F^{k-k_0}(\zeta))\to0$ modulo translations by $(1,0)$ as $k\to+\infty$, and
$|\tilde z(t)-\imath(t,b(t))|\to0$ as $t\to+\infty$. Then
$\Xi(\tilde z(t_0))\in W^s_{\Reg}(\gamma)$. The same holds with $t\le t_0$, $k\to-\infty$,
$t\to-\infty$ and $W^u_{\Reg}(\gamma)$. \textup{(}The sets $W^s_{\Reg}(\gamma)$,
$W^u_{\Reg}(\gamma)$ are defined as in Definition~\ref{def:dyn-link}(a), which makes sense
for every cycle; in the applications $\gamma$ is hyperbolic.\textup{)}
\end{lemma}

\begin{proof}
Let $b_*(t)=\varphi_{t,k_0d}(\zeta\bmod1)$. By Lemma~\ref{lem:ring-action} the curve
$\Xi(\imath(t,b_*(t)))$ describes $\gamma$. The maps $\varphi_{t,kd}$, $kd\le t\le(k+1)d$, are
the maps $\varphi_{t-kd,0}$, which are uniformly continuous on the compact set
$[0,d]\times\fA$ \textup{(}modulo translations\textup{)}; hence $\dist(b(t),b_*(t))\to0$, and
$|\imath(t,b(t))-\imath(t,b_*(t))|\to0$ by the uniform continuity of\/ $\imath$ on the compact
set $\fA^\sharp/T_d$. So $|\tilde z(t)-\imath(t,b_*(t))|\to0$. Let
$K_1\subset\widetilde{\mathcal V}$
be a compact set containing the images of $\tilde z$ and of $\imath(\fA^\sharp)$. Since $\Xi$ is
uniformly continuous on $K_1$, $\dist(\Xi(\tilde z(t)),\gamma)\to0$. By
Lemma~\ref{lem:ring-reduced}, $t\mapsto\Xi(\tilde z(t))$ is an orbit of $\phi^t$ in $\Reg$
described with the speed $1/ds(\Xi^*X)\ge1/\kappa$ with respect to the time of the flow, where
$\kappa=\max_{K_1}ds(\Xi^*X)$. Hence the time of the flow tends to $+\infty$ with $t$, and
$\phi^{t'}(\Xi(\tilde z(t_0)))$ is defined, lies in $\Reg$ for all $t'\ge0$ and tends to
$\gamma$.
\end{proof}

For a hyperbolic fixed point $\zeta$ of a $C^1$ diffeomorphism $G$ of\/ $\R^2$ we use the stable
manifold theorem \cite[Chapter~2, \S6]{PdM82}: there is a closed neighbourhood $B$ of
$\zeta$ such that $W^s_B=\{y:G^k(y)\in B\text{ for all }k\ge0\}$ is an embedded compact $C^1$
arc through $\zeta$, tangent to the stable eigenline, and there are $C\ge1$, $\nu<1$ with
$|G^k(y)-\zeta|\le C\nu^k|y-\zeta|$ for $y\in W^s_B$, $k\ge0$; similarly for $W^u_B$ and
$G^{-1}$. Hence the \emph{stable curve}
$W^s(\zeta;G)=\{y:G^k(y)\to\zeta\}$ is the increasing union of the embedded compact arcs
$G^{-k}(W^s_B)$, $k\ge0$, and similarly for the \emph{unstable curve} $W^u(\zeta;G)$.

\begin{lemma}[transversality on the annulus]\label{lem:ps-curves}
Let $\mathfrak o_1,\mathfrak o_2\subset\fA$ be periodic orbits of $f$ \textup{(}possibly
equal\textup{)} of types $(m_i,q_i)$ as in Lemma~\ref{lem:ring-action}, hyperbolic as fixed
points of $f^{q_i}$, with the cycles $\gamma_1,\gamma_2\subset\Reg$; let $\zeta_i$ be points of
their lifts and $G_i=F^{q_i}-(m_i,0)$. Then every point $y$ of\/
$W^u(\zeta_1;G_1)\cap W^s(\zeta_2;G_2)$ lies in $\Int\fA$,
$\Xi(\imath(0,y))\in W^u_{\Reg}(\gamma_1)\cap W^s_{\Reg}(\gamma_2)$, and if this point is a
link, then the two curves are transverse at $y$. If\/ $\Reg$ satisfies \ref{Pe3}, the set
$W^u(\zeta_1;G_1)\cap W^s(\zeta_2;G_2)$ is countable.
\end{lemma}

\begin{proof}
The cycles are hyperbolic by Proposition~\ref{prop:ring-cycles}\,(a). The rotation numbers
$d\mathsf h'(p_-)<d\mathsf h'(p_+)$ of the edges are irrational; by
Lemma~\ref{lem:tw-between}\,(a) a periodic orbit in $\fA$ has a rotation number between them,
hence strictly between them, and by Lemma~\ref{lem:tw-between}\,(b) the stable and unstable
curves of $\mathfrak o_i$ lie in $\Int\fA$; there $F=f$. By Lemma~\ref{lem:ps-asym}, applied
to the solution $\imath(t,\varphi_{t,0}(y))$ in both directions,
$x=\Xi(\imath(0,y))\in W^u_{\Reg}(\gamma_1)\cap W^s_{\Reg}(\gamma_2)$; the hypothesis of that
lemma holds because $G_2^k(y)\to\zeta_2$ implies $\dist(F^i(y),F^i(\zeta_2))\to0$ as
$i\to+\infty$, by the uniform continuity of\/ $F^r$, $0\le r<q_2$, on $\fA$ and
$F^{kq_2}(\zeta_2)=\zeta_2+(km_2,0)$, and similarly in the past.

Suppose that $x$ is a link and that the tangent lines of the two curves at $y$ coincide, equal
to $\ell$. Choose regular $C^1$ parametrizations $c^s(\theta)$, $c^u(\theta)$ of pieces of the
arcs $G_2^{-k_1}(W^s_B(\zeta_2))$ and $G_1^{l_1}(W^u_B(\zeta_1))$ with $c^s(0)=c^u(0)=y$ and
$(c^s)'(0)=(c^u)'(0)=e\ne0$, $e\in\ell$, and put $x_\theta=\Xi(\imath(0,c^s(\theta)))$. Let
$t_x$, $W_x$ and the neighbourhood\/ $\mathcal U$ of $\gamma_2$ be those of
Lemma~\ref{lem:ch-local}\,(b) for $x$; by (iii) of that lemma, $x_\theta\in W_x$ as soon as
$x_\theta$ lies in the neighbourhood of $x$ of the lemma and $\phi^t(x_\theta)$ is defined and
lies in\/ $\mathcal U$ for all $t\ge t_x$. We check this for small $|\theta|$. (1) By the
choice of $t_x$ in the proof of that lemma, $\phi^t(x)\in\mathcal U$ for $t\ge t_x$, and the
closure of this half-orbit, its union with $\gamma_2$, is a compact subset of\/ $\mathcal U$.
(2) The solutions through $\imath(0,c^s(\theta))$ and $\imath(0,y)$ lie on the suspension of
the ring; let $K_1\subset\widetilde{\mathcal V}$ be a compact set containing its image. Since
$\Xi$ is uniformly continuous on $K_1$ and maps the periodic solution of $\zeta_2$ onto
$\gamma_2$, it maps a neighbourhood of this solution in $K_1$ into\/ $\mathcal U$. (3) By the
exponential estimate, $G_2^k(c^s(\theta))\to\zeta_2$ uniformly in $\theta$, and the maps of the
restricted system over one step are uniformly continuous on $[0,d]\times\fA$ \textup{(}modulo
translations\textup{)}; so there is a time $T_2$ after which the solutions through
$\imath(0,c^s(\theta))$, for all small $|\theta|$, stay in the neighbourhood of (2), and their
images in\/ $\mathcal U$. (4) On $[0,T_2]$ these solutions converge uniformly to the solution
through $\imath(0,y)$ as $\theta\to0$. (5) By Lemma~\ref{lem:ring-reduced} the time of the
flow along the image of a solution is an increasing function of the time of the chart, with
the derivative $1/ds(\Xi^*X)$, which lies between the reciprocals of the maximum and the
minimum of $ds(\Xi^*X)>0$ on $K_1$; on $[0,T_2]$ it depends continuously on $\theta$,
uniformly. By (1), (4), (5) and the uniform continuity of\/ $\Xi$, for small $|\theta|$ the
points $\phi^t(x_\theta)$ lie in\/ $\mathcal U$ for the times $t\ge t_x$ of the flow which
correspond to times of the chart in $[0,T_2]$, and by (3) for the later ones. Hence
$x_\theta\in W_x$ for small $|\theta|$, and the vector $v=D\Xi\,D\imath(0,\cdot)\,e$, the
derivative of $x_\theta$ at $\theta=0$, is tangent to $W_x$, so $v\in E^s_x$.
In the same way, with $c^u$ in the negative time, $v\in E^u_x$. At a link
$E^u_x+E^s_x=T_x\Lambda_{F,E}$, and both
spaces have dimension $m+1$ and contain $X(x)$; hence $E^u_x\cap E^s_x=\R X(x)$, and $v=\mu
X(x)$.
Then $D\imath(0,\cdot)\,e=\mu\,\Xi^*X$; the left side is tangent to the slice $s=0$ and
$ds(\Xi^*X)>0$, so $\mu=0$ and $e=0$, a contradiction. So the curves are transverse at $y$.

Let $A_k=G_2^{-k}(W^s_B(\zeta_2))$ and $B_l=G_1^l(W^u_B(\zeta_1))$; these are embedded
compact $C^1$ arcs, increasing in $k$ and $l$, with unions $W^s(\zeta_2;G_2)$ and
$W^u(\zeta_1;G_1)$. If \ref{Pe3} holds, every point of $A_k\cap B_l$ is a point at which the
arcs are transverse. If $y_i\to y$ were distinct points of $A_k\cap B_l$, a subsequence of the
unit vectors $(y_i-y)/|y_i-y|$ would converge to a vector tangent to both arcs at $y$, since
the arcs are embedded and of class $C^1$; so $A_k\cap B_l$ is a compact set of isolated points,
hence finite, and the intersection of the curves is countable.
\end{proof}

\begin{lemma}[irrational rotation number]\label{lem:ps-irrational}
Let $\Reg$ satisfy \ref{Pe1} and \ref{Pe3}, let $c\in\mathsf C$ and let $U\in\mathcal U_c$ be
both a backward and a forward solution of class $c$. Then $\rot(c)\notin\Q$; in particular the
homeomorphism induced by $f$ on $\Gamma_c$ has the irrational rotation number $\rot(c)$.
\end{lemma}

\begin{proof}
By Proposition~\ref{prop:tw-graph}, $P_U=\R$, so the homeomorphism $g=g_U$ of
Proposition~\ref{prop:tw-order}\,(b) is the map induced by $F$ on the lifted graph $\Gamma_c$,
and its rotation number is $\rot(c)$. Suppose $\rot(c)=m/q$ in lowest terms and let
$G=g^q-m$, $G_F=F^q-(m,0)$. Every point of\/ $\Gamma_c$ lies on a bi-infinite sequence
calibrated by $U$. A fixed point $\xi$ of $G$ gives a periodic orbit of type $(m,q)$ on
$\Gamma_c$, calibrated by $U$, which has exactly $q$ points on the cylinder and minimizes
$W_{m,q}$ (Lemma~\ref{lem:tw-periodic}); by \ref{Pe1} and
Proposition~\ref{prop:ring-cycles}\,(b) the point $(\xi,w(\xi))$ is a hyperbolic fixed point of
$G_F$, hence an isolated fixed point. So the closed set of the fixed points of $G$ is
discrete, nonempty by Lemma~\ref{lem:tw-periodic}\,(a), and invariant under $x\mapsto x+1$.
Let $\xi<\xi'$ be neighbouring fixed points. The increasing homeomorphism $G$ maps
$(\xi,\xi')$ onto itself, and $G(x)-x$ has a constant sign there, say positive (the other case
is symmetric). Then for $x\in(\xi,\xi')$, $G^k(x)$ increases to a fixed point, which is $\xi'$,
as $k\to+\infty$, and decreases to $\xi$ as $k\to-\infty$. With
$\zeta=(\xi,w(\xi))$, $\zeta'=(\xi',w(\xi'))$ and $z=(x,w(x))$ we get
$G_F^k(z)=(G^k(x),w(G^k(x)))\to\zeta'$ and $G_F^{-k}(z)\to\zeta$, i.e.
$z\in W^u(\zeta;G_F)\cap W^s(\zeta';G_F)$. This set therefore contains an arc of\/ $\Gamma_c$,
which is uncountable, contrary to Lemma~\ref{lem:ps-curves}.
\end{proof}

\begin{lemma}[separation in compact sets]\label{lem:ps-cut}
Let $X$ be a compact metric space and $A,B\subset X$ disjoint closed sets such that no
connected subset of\/ $X$ meets both $A$ and $B$. Then $X=X_A\cup X_B$ with $X_A$, $X_B$
disjoint, open and closed, $A\subset X_A$, $B\subset X_B$.
\end{lemma}

\begin{proof}
Let $a\in A$. By Lemma~\ref{lem:wd-qc} the component of $a$, which does not meet $B$, is the
intersection of the open and closed sets containing $a$; their complements cover the compact
set $B$, so finitely many of them do, and the intersection $W_a$ of the corresponding sets is
open and closed, contains $a$ and does not meet $B$. Finitely many $W_a$ cover $A$; let
$X_A$ be their union and $X_B=X\setminus X_A$.
\end{proof}

\begin{proposition}[strict gap]\label{prop:ps-gap}
In the situation of Proposition~\ref{prop:ps-meetings} assume that\/ $\Reg$ satisfies \ref{Pe1},
\ref{Pe3} and that the passage satisfies \ref{M1}--\ref{M4}, \ref{K1}, \ref{K2}. Then there
is a bounded open set $V\subset\tilde{\mathcal Q}$, whose closure does not meet
$\{|z|=r_0\}$, such that
\[
 \min_{\partial V}D>\min_{\bar V}D=\min D .
\]
\end{proposition}

\begin{proof}
We regard $D$ as a function on $\hat{\mathcal Q}$ and on $\tilde{\mathcal Q}$; let $\hat Z$ and
$\tilde Z$ be the preimages of $Z$. Let $\Gamma=\Gamma_c$ and let $\cM$ be the minimal set of
$f|_\Gamma$, which is defined since $\rot(c)\notin\Q$ (Lemma~\ref{lem:ps-irrational}); the
setting of Section~\ref{sec:words} holds with $\mathcal D_f=\Int\fA$ by \ref{ps-F1} and
Lemma~\ref{lem:tw-regions}\,(b). We measure lengths of arcs of\/ $\Gamma$ by the lifted angle,
so that disjoint arcs have total length at most $1$, and we let $d_\Gamma$ be the distance on
$\Gamma$ induced by the distance on $\T$ of the angles; a closed arc containing two points
$y,y'$ has length at least $d_\Gamma(y,y')$.

\emph{Step 1: continua.} Let $\pi=\pi_-\circ\mathfrak m:\hat Z\to\Gamma$, with $\mathfrak m$
lifted as in
Proposition~\ref{prop:ps-meetings}\,(c); it is continuous and $\pi\circ T_d=f^{-1}\circ\pi$
(Lemma~\ref{lem:ps-bases}\,(b)). Let $C\subset\hat Z$ be compact and connected with more than
one point. Then $\mathfrak m(C)\subset\tilde\fM^\circ$ is compact, connected, has more than one point
\textup{(}$\mathfrak m$ is injective\textup{)}, and $\pi_\pm(\mathfrak m(C))\subset\Gamma$. By
Lemma~\ref{lem:ps-surface} and Theorem~\ref{thm:wd-compact}, $\pi(C)$ has more than one point
and lies in the closure $\bar G$ of a gap of\/ $\cM$; in particular $\bar G$ is a closed arc.

\emph{Step 2: crossings.} For $k\in\Z$ let $\hat Z_k=\hat Z\cap\{kd\le s\le(k+1)d\}$, a compact
set. A \emph{crossing} of the strip $k$ is a compact connected set $K\subset\hat Z_k$ which
meets $\{s=kd\}$ and $\{s=(k+1)d\}$. Let $\mathcal K$ be the set of the crossings of the strip
$0$, and suppose $\mathcal K\ne\varnothing$. We claim that
$b_0=\inf_{K\in\mathcal K}\operatorname{diam}_{d_\Gamma}\pi(K)>0$. Let $K_i\in\mathcal K$ with
$\operatorname{diam}\pi(K_i)\to b_0$. The functions $\delta_i=\dist(\cdot,K_i)$ on the compact
metric space $\hat Z_0$ are $1$-Lipschitz and bounded, so by the Arzel\`a--Ascoli theorem a
subsequence converges uniformly to a function $\delta$; let $K=\delta^{-1}(0)$. If
$y_i\in K_i$ and $y_i\to y$ along a subsequence, then $\delta(y)=\lim\delta_i(y_i)=0$; so
$K\ne\varnothing$. For every $x$ choose $y_i\in K_i$ with $|x-y_i|=\delta_i(x)$; a subsequence
converges to some $y\in K$, so $\dist(x,K)\le\delta(x)$; conversely $\delta(x)\le\delta(y)+|x-y|
=|x-y|$ for $y\in K$. Hence $\delta=\dist(\cdot,K)$, and $\sup|\delta_i-\delta|\to0$ means that
$K_i\to K$ in the Hausdorff metric: every point of\/ $K$ is a limit of points of\/ $K_i$, and
$K_i$ lies in the $\eps$-neighbourhood of\/ $K$ for large $i$. The set $K$ is connected: if
$K=K'\cup K''$ with disjoint nonempty compact $K',K''$ at distance $3\eps>0$, then for large $i$
the set $K_i$ lies in the union of the disjoint open $\eps$-neighbourhoods of\/ $K'$ and $K''$
and meets both, which contradicts its connectedness. The set $K$ meets both faces, since limits
of points of\/ $K_i$ on a face lie in $K$ and on the face. Thus $K\in\mathcal K$. If
$y,y'\in K$, there are $y_i,y'_i\in K_i$ converging to them, and
$d_\Gamma(\pi(y),\pi(y'))=\lim d_\Gamma(\pi(y_i),\pi(y'_i))\le b_0$. By Step~1,
$\operatorname{diam}\pi(K)>0$, so $b_0>0$. If $\mathcal K=\varnothing$ put $N=1$; otherwise let
$N$ be an integer with $Nb_0>1$.

\emph{Step 3: no long continua.} Let $K\subset\hat Z$ be compact and connected and meet
$\{s=k_1d\}$ and $\{s=k_2d\}$, $k_1<k_2$. We show that for $k_1\le k<k_2$ the set
$X=K\cap\{kd\le s\le(k+1)d\}$ contains a crossing of the strip $k$. The faces
$A=X\cap\{s=kd\}$, $B=X\cap\{s=(k+1)d\}$ are nonempty, because $s$ is continuous on the
connected set $K$. If no component of\/ $X$ met both $A$ and $B$, Lemma~\ref{lem:ps-cut} would
give $X=X_A\cup X_B$; then $K_1=(K\cap\{s\le kd\})\cup X_A$ and
$K_2=(K\cap\{s\ge(k+1)d\})\cup X_B$ are closed, nonempty, cover $K$, and are disjoint, because
$K\cap\{s\le kd\}\cap X_B\subset A\cap X_B=\varnothing$ and similarly for the other pairs; this
contradicts the connectedness of\/ $K$. Now let $k_1=0$, $k_2=N$, and let $K_k$ be crossings
of the strips $k=0,\dots,N-1$ contained in $K$. By Step~1, $\pi(K)\subset\bar G$ for one gap
$G$,
so $\pi(K_k)\subset\bar G$, and $T_d^{-k}K_k\in\mathcal K$ satisfies
$\pi(T_d^{-k}K_k)=f^k(\pi(K_k))\subset f^k(\bar G)$. The arcs $f^k(\bar G)$, $0\le k<N$, are
pairwise disjoint closures of gaps (Lemma~\ref{lem:wd-minimal}\,(e)), and each contains two
points at a distance at least $b_0$, so each has length at least $b_0$; hence $Nb_0\le1$, a
contradiction. If $\mathcal K=\varnothing$ the first part of this step already gives a
contradiction for $N=1$. Thus no compact connected subset of\/ $\hat Z$ meets both
$\{s=0\}$ and $\{s=Nd\}$. The same holds for every connected subset: its closure $K'$ in
the closed set $\hat Z$ is connected, and if it met both sets, then by the argument of the
beginning of this step, applied to the compact set $K'\cap\{0\le s\le Nd\}$ and to its
faces $\{s=0\}$, $\{s=Nd\}$, a component of this set would meet both, which has just been
excluded.

\emph{Step 4: a lift of the time.} By Step~3 and Lemma~\ref{lem:ps-cut}, applied to
$X=\hat Z\cap\{0\le s\le Nd\}$, $A=X\cap\{s=0\}$, $B=X\cap\{s=Nd\}$, there is a decomposition
$X=X_A\cup X_B$. The set $E=(\hat Z\cap\{s\le0\})\cup X_A$ is closed, and its complement
$(\hat Z\cap\{s\ge Nd\})\cup X_B$ is closed; so $E$ is open and closed in $\hat Z$,
$E\supset\hat Z\cap\{s\le0\}$ and $E\subset\{s<Nd\}$. The family $T_d^{-k}E$, $k\ge0$, is
locally finite, since $T_d^{-k}E\subset\{s<(N-k)d\}$; hence $V_0=\bigcup_{k\ge0}T_d^{-k}E$ is
open and closed in $\hat Z$, $\hat Z\cap\{s\le0\}\subset V_0\subset\{s<Nd\}$, and
$T_dV_0=V_0\cup T_dE\supset V_0$. The sets $T_d^kV_0$ increase with $k$, their union is
$\hat Z$ and their intersection is empty. For $y\in\hat Z$ let $k(y)$ be the least $k$ with
$y\in T_d^kV_0$; then $y\in T_d^{k(y)-1}F_0$, where $F_0=T_dV_0\setminus V_0$, and the sets
$T_d^kF_0$, $k\in\Z$, are pairwise disjoint and cover $\hat Z$. The set $F_0$ is open and
closed in $\hat Z$ and contained in $\{0<s<(N+1)d\}$, hence compact, and the projection
$F_0\to Z$ is a continuous bijection of a compact space, hence a homeomorphism.

\emph{Step 5: a compact piece in $\tilde{\mathcal Q}$.} We construct a nonempty compact set
$\tilde E\subset\tilde Z$ with $\dist(\tilde E,\tilde Z\setminus\tilde E)>0$. If $j=0$, then
$\tilde{\mathcal Q}=\hat{\mathcal Q}$ and we take $\tilde E=F_0$, which is compact, open and
closed in $\tilde Z$; a compact set and a disjoint closed set have positive distance.

Let $j=1$. For $\tilde Q\in\tilde{\mathcal Q}$ over a point of\/ $\hat Z$ and
$n\in\mathsf N_-(\tilde Q)$ let $\tilde A^0(\tilde Q)$ be the first coordinate of
\[
 F^{-n}\bigl(A^n_-(\tilde Q,p^n_-(\tilde Q)),\,p^n_-(\tilde Q)\bigr),
\]
the lifted angle of the label at the index
$0$. By \ref{ps-b2} and the proof of Proposition~\ref{prop:ps-meetings}\,(b) it does not depend on
$n$, it is continuous, and $\tilde A^0(\tilde Q+e_Y)=\tilde A^0(\tilde Q)+1$ because $F$
commutes with the translation by $(1,0)$. Hence $\Theta=\tilde A^0-\tilde Y$, $\tilde Y$ the
lifted coordinate $Y$, is a continuous function on $\hat Z$. Let $C$ be a component of\/ $F_0$.
By Step~1, $\pi(C)$ is a point or lies in the closure of a gap, a closed arc
$\{(a,w(a)):a\in[b',b'']+\Z\}$ with $b''-b'<1$; the angle of\/ $\pi(y)$, $y\in C$, has
therefore a
continuous lift $\alpha(y)\in[b',b'']$ \textup{(}a constant if\/ $\pi(C)$ is a point\textup{)}.
Then $\alpha-\tilde A^0(\tilde Q)\in\Z$ for every lift $\tilde Q$ of\/ $y$, so
$\tilde Y_C(y)=\alpha(y)-\Theta(y)$ is a continuous lift of the coordinate $Y$ on $C$, and
$\tilde C=\{(s,\tilde Y_C(y),z):y=(s,Y,z)\in C\}$ is a compact subset of\/ $\tilde Z$ which
projects homeomorphically onto $C$. Its translates $T_d^ke_Y^l\tilde C$, $(k,l)\ne(0,0)$, are
disjoint from it: for $k\ne0$ their projections to $\hat{\mathcal Q}$ lie in $T_d^kF_0$, and
for $k=0$, $l\ne0$, a common point would give $\tilde Y_C(y)+l=\tilde Y_C(y)$. Only finitely
many of these translates meet the bounded
$1$-neighbourhood of\/ $\tilde C$, and each of them is a compact set disjoint from $\tilde C$;
hence $\eta=\inf_{(k,l)\ne0}\dist(\tilde C,T_d^ke_Y^l\tilde C)>0$. Let $W$ be the open
$\eta/3$-neighbourhood of\/ $\tilde C$ in $\tilde{\mathcal Q}$. The projection
$\mathrm{pr}:\tilde{\mathcal Q}\to\mathcal Q$ is injective on $\bar W$: if\/ $y_2=gy_1$ with
$y_1,y_2\in\bar W$ and a nontrivial translation $g$, choose $c_i\in\tilde C$ with
$|y_i-c_i|\le\eta/3$; then $|gc_1-c_2|\le2\eta/3<\eta$, a contradiction. So $\mathrm{pr}$ is a
homeomorphism of\/ $\bar W$ onto its image, and $\mathrm{pr}(W)$ is open. The set
$C_Z=\mathrm{pr}(\tilde C)$ is a
component of\/ $Z$, because $F_0$ is open and closed in $\hat Z$ and homeomorphic to $Z$. Fix
$y_0\in C_Z$. By Lemma~\ref{lem:wd-qc} $C_Z$ is the intersection of the open and closed subsets
of\/ $Z$ containing $y_0$; their complements cover the compact set
$Z\setminus\mathrm{pr}(W)$, so
there is an open and closed set $E_Z\subset Z$ with $C_Z\subset E_Z\subset\mathrm{pr}(W)$. Let
$\tilde E=(\mathrm{pr}|_{\bar W})^{-1}(E_Z)$; it is compact, contained in $W$ \textup{(}by the
injectivity on $\bar W$ and $E_Z\subset\mathrm{pr}(W)$\textup{)}, and contained in $\tilde
Z$. If
$y_i\in\tilde Z\setminus\tilde E$ and $\dist(y_i,\tilde E)\to0$, then for large $i$, $y_i\in W$
and $\mathrm{pr}(y_i)\in Z\setminus E_Z$, a closed set; a subsequence converges to a point of\/
$\tilde E$, whose projection would lie in $E_Z\cap(Z\setminus E_Z)$. Hence
$\dist(\tilde E,\tilde Z\setminus\tilde E)>0$.

\emph{Step 6: the set $V$.} Let $0<\delta'<\dist(\tilde E,\tilde Z\setminus\tilde E)$ and
$\delta'<\dist(\tilde E,\{|z|=r_0\})$, which is positive by
Proposition~\ref{prop:ps-meetings}\,(c), and let $V$ be the open $\delta'$-neighbourhood of\/
$\tilde E$ in $\tilde{\mathcal Q}$. It is bounded, $\bar V$ does not meet $\{|z|=r_0\}$, and
$\partial V\subset\{\dist(\cdot,\tilde E)=\delta'\}$ is compact and disjoint from $\tilde Z$.
It is nonempty, since $\tilde{\mathcal Q}$ is connected and $V$ is a nonempty bounded open
set. Since $\tilde E\subset V$, $\min_{\bar V}D=\min D$, and $D>\min D$ on the compact set
$\partial V$.
\end{proof}

\subsection{The independent change of two classes}\label{ss:ps-classes}

\begin{lemma}[active arguments]\label{lem:ps-support}
Let $u\in\mathsf C^\circ$, $Q\in\tilde{\mathcal Q}$, $n\in\mathsf N_-(Q)$, let $J\subset
\mathsf I^n_-(Q)$
be an interval, and let $U$ be a backward solution of class $u$. Suppose that
$q\mapsto H^n_-[U](Q,q)$ restricted to $J$ has a minimum at an interior point $p$ of\/ $J$, and
put $a=A^n_-(Q,p)$. Then every sequence $(x_i)_{i\le0}$ calibrated by $U$ with $x_0=a$ has the
end momentum $p$, so that $(a,p)$ is the end point, with its end momentum, of a backward
calibrated half-orbit $(x_i,p_i)_{i\le0}$ of\/ $U$; moreover $f^{-1}(a,p)=(x_{-1},p_{-1})$ and
$U(a)-U(x_{-1})=L(x_{-1},a)+\aM(u)$. Symmetrically, if\/ $n\in\mathsf N_+(Q)$, $U$ is a
forward solution of class $u$ and $q\mapsto H^n_+[U](Q,q)$ has a maximum on $J\subset \mathsf I^n_+(Q)$
at an interior point $p$, then $(a,p)$, $a=A^n_+(Q,p)$, is the first point, with its end
momentum, of a forward calibrated half-orbit $(x_i,p_i)_{i\ge0}$ of\/ $U$, $f(a,p)=(x_1,p_1)$
and $U(x_1)-U(a)=L(a,x_1)+\aM(u)$.
\end{lemma}

\begin{proof}
For fixed $Q$ the map $q\mapsto A^n_-(Q,q)$ is a decreasing $C^1$ diffeomorphism of\/ $J$ onto
an interval $A(J)$ with the inverse $y\mapsto q(y)$. The function
$\varsigma(y)=S^n_-(Q,q(y))$ is of class $C^1$ on $A(J)$ and, by
Lemma~\ref{lem:ps-action}\,(i), $\varsigma'(y)=-q(y)\,\partial_pA^n_-\cdot q'(y)=-q(y)$. The
function $\varsigma+U$ has a minimum at the interior point $a$ of\/ $A(J)$, so for $y$ near $a$
\[
 U(y)\ge U(a)+\varsigma(a)-\varsigma(y)=U(a)+p\,(y-a)+o(|y-a|):
\]
$U$ has at $a$ a lower support of class $C^1$ with the slope $p$. Let $(x_i)_{i\le0}$ be
calibrated by $U$ with $x_0=a$ (it exists by Lemma~\ref{lem:tw-calibrated}\,(c)) and let
$p_0=L_y(x_{-1},a)$ be its end momentum. By Lemma~\ref{lem:tw-calibrated}\,(c),
$U(y)\le U(a)+p_0(y-a)+K(y-a)^2/2$ with the constant $K$ of \eqref{eq:tw-RBK}. Comparing the
two inequalities for $y>a$ and for $y<a$ we get $p=p_0$. By
Lemma~\ref{lem:tw-calibrated}\,(c), $F(x_{-1},p_{-1})=(a,p)$; since $(a,p)\in\Int\fA$, \ref{ps-F1}
gives $f^{-1}(a,p)=F^{-1}(a,p)=(x_{-1},p_{-1})$, and the last identity is the calibration of
the link $(x_{-1},x_0)$. The forward case is symmetric: $\varsigma+U$ has a maximum at $a$, so
$U(y)\le U(a)+p(y-a)+o(|y-a|)$, while $U(y)\ge U(a)+p_0(y-a)-K(y-a)^2/2$ with
$p_0=-L_x(a,x_1)$; hence $p=p_0$ and $F(a,p)=(x_1,p_1)=f(a,p)$.
\end{proof}

\begin{proposition}[two classes]\label{prop:ps-classes}
In the situation of Proposition~\ref{prop:ps-gap} assume also that\/ $\Reg$ satisfies
\ref{Pe2}, and let $U^\pm_b$, $b\in\mathsf C^\circ$, be the solutions normalized by $U(0)=0$
\textup{(}Proposition~\ref{prop:tw-continuity} and \ref{ps-F3}\textup{)}. There is $\eps>0$ such
that for all classes $u,v\in\mathsf C$ with
$|u-c|<\eps$, $|v-c|<\eps$ there are a point $w$ of the meeting set and indices $n_-$, $n_+$,
admissible at the coordinate $Q$ of $w$, such that the label of $w\in\mathcal W^-$ read at
$n_-$ is the end point, with its end momentum, of a calibrated half-orbit $(x_i,p_i)_{i\le0}$
of the backward solution $U^-_u$, and the label of $w\in\mathcal W^+$ read at $n_+$ is the first
point, with its end momentum, of a calibrated half-orbit $(x_i,p_i)_{i\ge0}$ of the forward
solution $U^+_v$.
\end{proposition}

\begin{proof}
\emph{Constants.} By the uniqueness of the normalized solutions, $U-U(0)=U^-_c=U^+_c$.
Replacing $U$ by $U-U(0)$ changes $H^n_-[U]$ and $H^n_+[U]$ by the same constant, hence does
not change $D$, $Z$ and $V$; so we may assume $U=U^-_c=U^+_c$. Let $V$ be the set of
Proposition~\ref{prop:ps-gap} and $\gamma_V=\min_{\partial V}D-\min D>0$. Let $\delta_1>0$ be
half the distance from the lifted $\Gamma_c$ to the complement of the lifted $\Int\fA$, $N_1$
the
closed $\delta_1$-neighbourhood of the lifted $\Gamma_c$, and $\Lambda\ge1$ a bound for the
norms
of $Df$ and of\/ $D(f^{-1})$ on $N_1$ \textup{(}finite by periodicity\textup{)}. Put
\[
 r=\frac{\min(\delta_1,\varrho_c/2)}{2\Lambda(1+C_A)^2},\qquad r'=\frac r{\Lambda(1+C_A)},\qquad
 R_0=\Lambda(1+C_A)\,r ,
\]
and $J^n_\pm(Q)=[p^n_\pm(Q)-r,\,p^n_\pm(Q)+r]$. We write $z^n_\pm(Q,q)=(A^n_\pm(Q,q),q)$ and
$z^n_{\pm,0}(Q)=z^n_\pm(Q,p^n_\pm(Q))\in\Gamma_c$. For $|q-p^n_\pm(Q)|\le R_0$ the arc
$q'\mapsto z^n_\pm(Q,q')$ between $p^n_\pm(Q)$ and $q$ has length at most
$(1+C_A)R_0\le\frac12\delta_1$ by \ref{ps-b3}, so it lies in $N_1$; and
$|q-c|\le\frac12\varrho_c+R_0<\varrho_c$. Hence $q\in \mathsf I^n_\pm(Q)$, and in particular
$J^n_\pm(Q)\subset \mathsf I^n_\pm(Q)$.

\emph{Transfer between neighbouring indices.} Let $n,n+1\in\mathsf N_\pm(Q)$; recall from the
proof of Proposition~\ref{prop:ps-meetings}\,(b) that $f(z^n_{\pm,0}(Q))=z^{n+1}_{\pm,0}(Q)$.
(i)
\emph{If\/ $q\in J^n_\pm(Q)$, then $f(z^n_\pm(Q,q))=z^{n+1}_\pm(Q,\tilde q)$ with
$|\tilde q-p^{n+1}_\pm(Q)|\le\Lambda(1+C_A)|q-p^n_\pm(Q)|\le R_0$; if\/
$|q-p^n_\pm(Q)|\le r'$, then $\tilde q\in J^{n+1}_\pm(Q)$.} Indeed, integrating $Df$ along the
arc of the curve $z^n_\pm(Q,\cdot)$, which lies in $N_1$, we get
$|f(z^n_\pm(Q,q))-f(z^n_{\pm,0})|\le\Lambda(1+C_A)|q-p^n_\pm|$, which bounds the difference
of the
momenta; then $\tilde q\in\mathsf P_{\mathsf C}$, and \ref{ps-b2} gives the form of the image. (ii)
\emph{For every $q'$ with $|q'-p^{n+1}_\pm(Q)|\le r'$ there is $q\in J^n_\pm(Q)$ with
$f(z^n_\pm(Q,q))=z^{n+1}_\pm(Q,q')$.} The map $q\mapsto\tilde q$ of (i) is continuous on
$J^n_\pm(Q)$, and injective, since $f$ and $q\mapsto z^n_\pm(Q,q)$ are; so it is strictly
monotone, and its image is an interval containing $p^{n+1}_\pm$. For $q=p^n_\pm\pm r$ the arc of
$z^{n+1}_\pm(Q,\cdot)$ between $p^{n+1}_\pm$ and $\tilde q$ lies in $N_1$, and integrating
$D(f^{-1})$ along it, $r\le|z^n_\pm(Q,q)-z^n_{\pm,0}|\le\Lambda(1+C_A)|\tilde q-p^{n+1}_\pm|$.
Hence the image contains $[p^{n+1}_\pm-r',p^{n+1}_\pm+r']$.

\emph{Closeness.} The set $\mathsf N=\bigcup_{Q\in\bar V}(\mathsf N_-(Q)\cup\mathsf N_+(Q))$ is
finite, the sets $K^n_\pm=\{(Q,q):Q\in\bar V,\ n\in\mathsf N_\pm(Q),\ |q-p^n_\pm(Q)|\le r\}$ are
compact, and $|A^n_\pm|\le\mathsf A$ on them for some $\mathsf A$. For classes $u,v$ put
\[
 E(u,v)=\sup_{|y|\le\mathsf A}\bigl(|U^-_u(y)-U(y)|+|U^+_v(y)-U(y)|\bigr)
 +\max_{n\in\mathsf N}|n|\,\bigl(|\aM(u)-\aM(c)|+|\aM(v)-\aM(c)|\bigr).
\]
By Proposition~\ref{prop:tw-continuity} and the continuity of\/ $\aM$
(Proposition~\ref{prop:tw-alpha}), $E(u,v)\to0$ as $u,v\to c$. Choose $\eps>0$ such that
$(c-\eps,c+\eps)\subset\mathsf C^\circ$ and $E(u,v)<\min(\frac14\gamma_V,\frac3{16}c_Ar'^2)$ for
$|u-c|,|v-c|<\eps$, and fix such $u,v$. Then
$|H^n_-[U^-_u]-H^n_-[U]|\le E$ on $K^n_-$ and $|H^n_+[U^+_v]-H^n_+[U]|\le E$ on $K^n_+$.

\emph{Step 1: the new extremal values.} For $Q\in\bar V$ we put
\begin{align*}
 m^n(Q)&=\min\nolimits_{q\in J^n_-(Q)}H^n_-[U^-_u](Q,q)&&(n\in\mathsf N_-(Q)),\\
 M^n(Q)&=\max\nolimits_{q\in J^n_+(Q)}H^n_+[U^+_v](Q,q)&&(n\in\mathsf N_+(Q)).
\end{align*} If $q$ is a minimum point, then by
\eqref{eq:ps-quad}
\[
\begin{aligned}
 \tfrac38c_A(q-p^n_-)^2&\le H^n_-[U](Q,q)-h_-(Q)\le H^n_-[U^-_u](Q,q)+E-h_-(Q)\\
 &\le H^n_-[U^-_u](Q,p^n_-)+E-h_-(Q)\le2E,
\end{aligned}
\]
so $|q-p^n_-(Q)|<r'$: every minimum point is interior. Likewise every maximum point $q$ of\/
$M^n(Q)$ satisfies $|q-p^n_+(Q)|<r'$. Moreover $|m^n-h_-|\le E$ and $|M^n-h_+|\le E$. The
function
$m^n$ is continuous on the compact set $\bar V_n=\{Q\in\bar V:n\in\mathsf N_-(Q)\}$, being the
minimum over $|t|\le r$ of the uniformly continuous function
$(Q,t)\mapsto H^n_-[U^-_u](Q,p^n_-(Q)+t)$; similarly for $M^n$.

\emph{Step 2: gluing.} Let $n,n+1\in\mathsf N_-(Q)$. If $q$ is a minimum point of $m^n(Q)$,
then by (i) $f(z^n_-(Q,q))=z^{n+1}_-(Q,\tilde q)$ with $\tilde q\in J^{n+1}_-(Q)$, and by
Lemma~\ref{lem:ps-action}\,(ii) and \eqref{eq:tw-K} for $U^-_u$,
\[
 H^{n+1}_-[U^-_u](Q,\tilde q)-H^n_-[U^-_u](Q,q)=U^-_u(A')-U^-_u(A)-L(A,A')-\aM(u)\le0,
\]
with $A=A^n_-(Q,q)$, $A'=A^{n+1}_-(Q,\tilde q)$; so $m^{n+1}(Q)\le m^n(Q)$. If $q'$ is a minimum
point of $m^{n+1}(Q)$, then by (ii) there is $q\in J^n_-(Q)$ with
$f(z^n_-(Q,q))=z^{n+1}_-(Q,q')$, and by Lemma~\ref{lem:ps-support}, applied with the
interval $J=J^{n+1}_-(Q)$, we have $z^n_-(Q,q)=f^{-1}(z^{n+1}_-(Q,q'))=(x_{-1},p_{-1})$, and the
link
$(x_{-1},A^{n+1}_-(Q,q'))$ is calibrated by $U^-_u$; hence the difference above vanishes and
$m^n(Q)\le m^{n+1}(Q)$. For the sign $+$, let $q$ be a maximum point of $M^n(Q)$; by
Lemma~\ref{lem:ps-support} and (i), $f(z^n_+(Q,q))=(x_1,p_1)=z^{n+1}_+(Q,\tilde q)$,
$\tilde q\in J^{n+1}_+(Q)$, with a calibrated link, so
$M^{n+1}(Q)\ge H^{n+1}_+[U^+_v](Q,\tilde q)=M^n(Q)$; and if $q'$ is a maximum point of
$M^{n+1}(Q)$ and $q$ is given by (ii), then \eqref{eq:tw-K} for $U^+_v$ gives
$M^{n+1}(Q)\le H^n_+[U^+_v](Q,q)\le M^n(Q)$. Thus $m(Q)=m^n(Q)$ and $M(Q)=M^n(Q)$ do not depend
on the admissible $n$; by the pasting lemma on the finitely many closed sets $\bar V_n$ they are
continuous on $\bar V$, and so is $D_{u,v}=m-M$, with $|D_{u,v}-D|\le2E<\frac12\gamma_V$.

\emph{Step 3: an interior minimum.} Let $Q_*\in V$ with $D(Q_*)=\min D$. For $Q\in\partial V$,
$D_{u,v}(Q)>D(Q)-\frac12\gamma_V\ge\min D+\frac12\gamma_V>D_{u,v}(Q_*)$. Hence $D_{u,v}$
attains its
minimum over $\bar V$ at a point $Q_0=(s_0,Y_0,z_0)\in V$; note that $|z_0|<r_0$.

\emph{Step 4: touching.} Choose $n_-$ with $n_-d-s_0\in[-H-d,-H+d]$ and $n_+$ with
$n_+d-s_0\in[H-d,H+d]$; they are admissible for $|s-s_0|<d$. Let $p_-$ be a minimum point of
$m^{n_-}(Q_0)$ and $p_+$ a maximum point of $M^{n_+}(Q_0)$, and
$a_\pm=A^{n_\pm}_\pm(Q_0,p_\pm)$.
By \ref{ps-b3} and the inverse function theorem the map $(Q,q)\mapsto(Q,A^{n_\pm}_\pm(Q,q))$ has a
$C^1$ inverse $(Q,y)\mapsto(Q,P_\pm(Q,y))$ near $(Q_0,a_\pm)$, and
$\partial_QA^{n_\pm}_\pm+\partial_pA^{n_\pm}_\pm\,\partial_QP_\pm=0$ at $(Q,P_\pm(Q,a_\pm))$.
Hence,
by Lemma~\ref{lem:ps-action}\,(i), the function
$\Sigma_\pm(Q)=S^{n_\pm}_\pm(Q,P_\pm(Q,a_\pm))$ is
of class $C^1$ near $Q_0$ and
\[
 d\Sigma_\pm=\lambda^{n_\pm}_\pm\bigl(Q,P_\pm(Q,a_\pm)\bigr)\cdot dQ-
 P_\pm\bigl(\partial_QA^{n_\pm}_\pm+\partial_pA^{n_\pm}_\pm\partial_QP_\pm\bigr)dQ
 =\lambda^{n_\pm}_\pm\bigl(Q,P_\pm(Q,a_\pm)\bigr)\cdot dQ .
\]
Since $|p_\pm-p^{n_\pm}_\pm(Q_0)|<r'<r$, for $Q$ near $Q_0$ we have
$P_\pm(Q,a_\pm)\in J^{n_\pm}_\pm(Q)$, hence $m(Q)\le H^{n_-}_-[U^-_u](Q,P_-(Q,a_-))$ and
$M(Q)\ge H^{n_+}_+[U^+_v](Q,P_+(Q,a_+))$. The function
\[
 \Psi(Q)=\Sigma_-(Q)+U^-_u(a_-)-n_-\aM(u)-\Sigma_+(Q)-U^+_v(a_+)+n_+\aM(v)
\]
is therefore of class $C^1$ near $Q_0$, $\Psi\ge D_{u,v}\ge D_{u,v}(Q_0)=\Psi(Q_0)$ near $Q_0$,
and $Q_0$ is an interior point. So $d\Psi(Q_0)=0$, i.e.
$\lambda^{n_-}_-(Q_0,p_-)=\lambda^{n_+}_+(Q_0,p_+)$, all components including $\lambda_s$.
Thus $w=\hat w^{n_-}_-(Q_0,p_-)=\hat w^{n_+}_+(Q_0,p_+)$ is a point of the meeting set, and its
labels read at $n_-$ and at $n_+$ are $(a_-,p_-)$ and $(a_+,p_+)$. Since $p_-$
is an interior minimum point of $H^{n_-}_-[U^-_u](Q_0,\cdot)$ on $J^{n_-}_-(Q_0)$ and $p_+$ an
interior maximum point of $H^{n_+}_+[U^+_v](Q_0,\cdot)$ on $J^{n_+}_+(Q_0)$,
Lemma~\ref{lem:ps-support} gives the assertions on the half-orbits.
\end{proof}

\subsection{Links and chains}\label{ss:ps-links}

\begin{theorem}[links between anchors of close classes]\label{thm:ps-links}
Let a twist chart, a ring and a passage for\/ $\mathsf C$ be given as above, and let\/ $\Reg$
satisfy the periodic exclusions \ref{Pe1}--\ref{Pe3} and the passage satisfy
\ref{M1}--\ref{M4}, \ref{K1}, \ref{K2}. Then every $c\in\mathsf C$ has an open neighbourhood
$\mathsf C_c$ such that for any interior classes $u,v\in\mathsf C_c\cap\mathsf C$ of rational
plateaux the anchors $\gamma_u$, $\gamma_v$ either coincide or are joined by a link from
$\gamma_u$ to $\gamma_v$ in $\Reg$, and by a link from $\gamma_v$ to $\gamma_u$.
\end{theorem}

\begin{proof}
By \ref{ps-F3} the normalized solutions $U^\pm_b$, $b\in\mathsf C^\circ$, are unique and
continuous in
$b$, and the anchors $\gamma_u$, $\gamma_v$ are hyperbolic cycles in $\Reg$, the images of the
minimizing cycles $\mathfrak o_{\rot(u)}$, $\mathfrak o_{\rot(v)}\subset\Int\fA$ (here an
interior class of a rational plateau is an interior point of\/ $\rot^{-1}(m/q)$, as in
Remark~\ref{rem:tw-plateau} and Definition~\ref{def:tw-anchor}). It suffices to find
$\mathsf C_c$ such that for all such $u,v$ there is a point of
$W^u_{\Reg}(\gamma_u)\cap W^s_{\Reg}(\gamma_v)$; by \ref{Pe3} it is a link, and exchanging $u$
and $v$ gives the link in the other direction.

\emph{Case $D_c\not\equiv0$.} Let $\eps$ be given by Proposition~\ref{prop:tw-connection} for
the interval $\mathsf C^\circ$, and $\mathsf C_c=(c-\eps,c+\eps)\cap\mathsf C^\circ$. For
$u,v$ as in
the statement we get an orbit $(x_i,p_i)_{i\in\Z}$ of $F$ whose past is a backward calibrated
half-orbit of class $u$ and whose future is a forward calibrated half-orbit of class $v$, with
the common end momentum $p_0$. By \ref{ps-F2} both half-orbits lie in $\Int\fA$, so the orbit is an
orbit of $f$ in $\Int\fA$, and by Corollary~\ref{cor:tw-connection} it is asymptotic as
$i\to-\infty$ to an orbit of\/ $\mathfrak o_{\rot(u)}$ and as $i\to+\infty$ to an orbit of\/
$\mathfrak o_{\rot(v)}$. By Lemma~\ref{lem:ps-asym}, applied to the solution
$\imath(t,\varphi_{t,0}(x_0\bmod1,p_0))$ in both directions, the point
$\Xi(\imath(0,(x_0\bmod1,p_0)))$ lies in $W^u_{\Reg}(\gamma_u)\cap W^s_{\Reg}(\gamma_v)$.

\emph{Case $D_c\equiv0$.} Let $\eps$ be given by Proposition~\ref{prop:ps-classes} and
$\mathsf C_c=(c-\eps,c+\eps)$. For $u,v$ as in the statement let $w$, $n_\pm$ and the
half-orbits
be as in that proposition, and let $\hat w$ be a lift of\/ $w$ to $\hat{\mathcal S}$ with these
indices. The past label $(x_0,p_0)$ lies in $\Int\fA$ by \ref{ps-F2}, so
$\hat w\in\hat{\mathcal W}^-_\circ$, and by Lemma~\ref{lem:ps-bases}\,(b) its base solution
satisfies $b_{\hat w}((n_-+i)d)=f^i(x_0,p_0)=(x_i,p_i)$ modulo one for $i\le0$ \textup{(}the
half-orbit is an orbit of $F$ in $\fA$, where $F=f$\textup{)}. By
Proposition~\ref{prop:tw-plateau}\,(c) and Remark~\ref{rem:tw-plateau} there is a point
$\zeta_-$ of the lift of\/ $\mathfrak o_{\rot(u)}$ with $|(x_i,p_i)-F^i(\zeta_-)|\to0$ as
$i\to-\infty$. By Lemma~\ref{lem:ps-bases}\,(b), $\tilde z_{\hat w}$ is defined for all
$t\le s$, has its image in a compact set, and $|\tilde z_{\hat w}(t)-\imath(t,b_{\hat
w}(t))|\to0$
as $t\to-\infty$. Lemma~\ref{lem:ps-asym} gives $\Xi(w)\in W^u_{\Reg}(\gamma_u)$. The same
argument with the forward half-orbit of\/ $U^+_v$ gives $\Xi(w)\in W^s_{\Reg}(\gamma_v)$.
\end{proof}

\begin{corollary}[chain in a ring]\label{cor:ps-chain}
Under the hypotheses of Theorem~\ref{thm:ps-links}, for any two interior classes
$u,v\in\mathsf C$ of rational plateaux there is a chain in $\Reg$ from $\gamma_u$ to $\gamma_v$.
\end{corollary}

\begin{proof}
We may assume $u<v$; the case $u>v$ is the same with the roles of the end points exchanged,
since the links of Theorem~\ref{thm:ps-links} exist in both directions, and for $u=v$ the
sequence $(\gamma_u)$ is a chain. The sets $\mathsf C_c\cap\mathsf C$, $c\in\mathsf C$, form an
open cover of the compact interval $\mathsf C$; let $\delta>0$ be a Lebesgue number of it, so
that every subset of\/ $\mathsf C$ of diameter less than $\delta$ lies in one $\mathsf C_c$. Let
$u=t_0<t_1<\dots<t_k=v$ with $t_{i+1}-t_i<\delta/3$. For $0<i<k$ the open interval
$(t_i-\delta/4,t_i+\delta/4)\cap(u,v)$ is contained in $\mathsf C^\circ$, so by
Proposition~\ref{prop:tw-density} and \ref{ps-F3} it contains an interior class $t'_i$ of a
rational
plateau; this plateau may stick out of\/ $\mathsf C$, which does not matter, since its anchor is
defined by Remark~\ref{rem:tw-plateau}. Put $t'_0=u$, $t'_k=v$. Then
$|t'_{i+1}-t'_i|<\delta/3+\delta/2<\delta$, so $t'_i$, $t'_{i+1}$ lie in one $\mathsf C_c$, and
by Theorem~\ref{thm:ps-links} the anchors $\gamma_{t'_i}$, $\gamma_{t'_{i+1}}$ coincide or are
joined by a link from the first to the second. In the first case
$(\gamma_{t'_i},\gamma_{t'_{i+1}})$
is a transfer pair by Lemma~\ref{lem:ch-compose}\,(a), in the second by
Proposition~\ref{prop:ch-link}. Hence $\gamma_{t'_0},\dots,\gamma_{t'_k}$ is a chain in $\Reg$
from $\gamma_u$ to $\gamma_v$.
\end{proof}

\begin{remark}[constants]\label{rem:ps-constants}
The numbers $\eps$ of Propositions~\ref{prop:tw-connection} and~\ref{prop:ps-classes}, the
number $N$ and the length $b_0$ of the proof of Proposition~\ref{prop:ps-gap}, the set $V$ and
the length of the chain of Corollary~\ref{cor:ps-chain} depend on the system and on the class,
without any uniformity: they are obtained by compactness arguments for one fixed system. The
gap $\min_{\partial V}D-\min D$ may be arbitrarily small. Nothing in the argument gives the
transversality of the meeting which is found, or the nondegeneracy of the minimum of\/
$D_{u,v}$: the transversality of the link comes from \ref{Pe3} alone.
\end{remark}
}{}
\section{Common anchors}\label{sec:common}

A route is covered by many twist charts: the units of action of the charts are small, and
the charts change with the centre, with the accuracy, with the clock and with the kind of
normal form. Inside one chart the anchors are joined by chains
\textup{(}Corollary~\ref{cor:ps-chain}\textup{)}. To pass from one chart to the next we
show that the two charts have an anchor in common: one and the same cycle of the level is
an anchor in both. Then the chains of the two charts are joined at this cycle, and no
error accumulates along the route, because nothing is compared except the cycles
themselves. The proof compares the actions of the two candidates: each of them minimizes
the action in its own chart, and by \eqref{eq:ring-sum} both variational problems measure
the same quantity, the action $\mathcal A$ of the cycle, up to a positive factor.

\subsection{Windings}\label{ss:common-windings}
Let a twist chart in $\Reg$ be given, in the situation of Lemma~\ref{lem:ring-gf}. For a
closed curve in $\Reg$ its \emph{winding} is the homology class in $H_1(\T^n)=\Z^n$ of its
projection to the torus of the angles $\theta$. Let $w_a,w_s\in\Z^n$ be the windings of the
images under\/ $\Xi\circ\imath$ of the circles
\[
 a\mapsto(0,a,p),\qquad s\mapsto(s,a,p)
\]
of $(\R/d\Z)\times\T\times\mathsf P$; they do not depend on the point. The pair $(w_a,w_s)$
is the \emph{frame} of the chart. We always assume that $w_a$ and $w_s$ are linearly
independent; this holds for all the charts of this paper, because the time $s$ is
proportional to an angle of a clock chart whose winding along the first circle is zero and
along the second one is not, while the first circle has a nonzero winding.

\begin{lemma}\label{lem:common-winding}
Let $(a_i,p_i)_{0\le i\le q}$ be an orbit of the step $f$ in\/ $\R\times\mathsf P''$ with
$a_q=a_0+M$, $p_q=p_0$. The winding of the corresponding closed curve in $\Reg$ is
$M\,w_a+q\,w_s$. Consequently, the type $(M,q)$ of a periodic orbit of $f$ is determined
by the winding of its cycle and by the number of times the cycle is described.
\end{lemma}

\begin{proof}
The solution of the restricted system on the interval $[0,qd]$ is a closed curve in
$(\R/d\Z)\times\T\times\mathsf P$, which is homotopic to the product of the $q$-th power of
the second circle and of the $M$-th power of the first one. The second assertion follows
from the linear independence of the frame.
\end{proof}

For a set\/ $\mathsf P^\flat\subset\mathsf P$ we say that a cycle $\gamma$ in $\Reg$
\emph{lies on the graph of the chart over\/ $\mathsf P^\flat$} if it is the image under\/
$\Xi\circ\imath$ of a closed solution of the restricted system with values in\/
$\T\times\mathsf P^\flat$. By \ref{T3r} this is the case if $\gamma$ is the image under\/
$\Xi$ of a closed solution of the system of the chart which lies in the tube and whose
points, which then lie on the graph, have their coordinates $p$ in\/ $\mathsf P^\flat$;
in the applications this is verified by estimates of the position of the cycle.

\subsection{The comparison}\label{ss:common-comparison}

\begin{proposition}[a common anchor]\label{prop:common}
Let two twist charts in $\Reg$ be given, both in the situation of
Lemma~\ref{lem:ring-gf}, with the steps $f_1,f_2$, the step functions $L_1,L_2$, the
frames $(w^1_a,w^1_s)$, $(w^2_a,w^2_s)$ and the multipliers $\mu_1,\mu_2$. Assume that
$\mu_1\mu_2>0$ and that\/ $\Reg$ satisfies \ref{Pe2}. Let $(M_1,q_1)$ and $(M_2,q_2)$ be
pairs of coprime integers, $q_1,q_2\ge1$, with
\begin{equation}\label{eq:common-windings}
 M_1\,w^1_a+q_1\,w^1_s=M_2\,w^2_a+q_2\,w^2_s .
\end{equation}
For $i=1,2$ let $\gamma_i$ be the cycle of a minimizer of the function $W_{M_i,q_i}$ of the
$i$-th chart, lying on the graph of this chart over\/ $\mathsf P_i''$. If $\gamma_2$ lies
on the graph of the first chart over\/ $\mathsf P_1''$ and $\gamma_1$ lies on the graph of
the second chart over\/ $\mathsf P_2''$, then $\gamma_1=\gamma_2$.
\end{proposition}

\begin{proof}
The cycle $\gamma_1$ is described once by its orbit of $f_1$, by
Lemma~\ref{lem:tw-periodic}, which applies because $M_1/q_1$ is the rotation number of a
class \textup{(}the remark after Lemma~\ref{lem:ring-gf}\textup{)}, and by
Lemma~\ref{lem:ring-action}, so its winding is the vector
\eqref{eq:common-windings}; the same holds for $\gamma_2$. On the graph of the first chart
$\gamma_2$ corresponds to a periodic orbit of $f_1$ which describes it once, because\/
$\Xi\circ\imath$ is injective. By Lemma~\ref{lem:common-winding} its type $(M,q)$ satisfies
$M\,w^1_a+q\,w^1_s=M_1\,w^1_a+q_1\,w^1_s$, hence $(M,q)=(M_1,q_1)$. The orbit lies in the
set where $f_1$ is the map defined by $L_1$, so its sequence of angles is a periodic
sequence of type $(M_1,q_1)$ whose sum of $L_1$ is given by \eqref{eq:ring-sum}. The
minimality of $\gamma_1$ gives
\[
 \mu_1\,\mathcal A(\gamma_1)\le\mu_1\,\mathcal A(\gamma_2),
\]
the other terms of \eqref{eq:ring-sum} being the same for the two cycles. In the same way,
in the second chart $\mu_2\,\mathcal A(\gamma_2)\le\mu_2\,\mathcal A(\gamma_1)$. Since
$\mu_1$ and $\mu_2$ have the same sign, $\mathcal A(\gamma_1)=\mathcal A(\gamma_2)$, and
by \ref{Pe2} the cycles coincide.
\end{proof}

\begin{remark}\label{rem:common}
\begin{enumerate}[label=\textup{(\arabic*)},leftmargin=*]
\item The equality of the rotation numbers alone would not give the conclusion: two
different cycles can have the same winding. What is used is that each chart sees the other
candidate as a competitor of its own minimizer.
\item The multiplier of a twist chart is $\mu=1/(c_\Xi\sigma)$. In all the charts of this
paper $c_\Xi>0$: the reduced charts are obtained from a clock chart by positive scalings of
the momenta and of the time, by exact changes of variables and by restrictions to invariant
graphs. Hence the condition $\mu_1\mu_2>0$ means that the two charts have the same sign
$\sigma$, that is, that the twists of their kept pairs have the same sign before the
normalization.
\item The numbers of turns $q_1$ and $q_2$ of the two clocks need not be equal, and the two
steps are maps of different sections; nothing is assumed about the relation between the
two sections.
\end{enumerate}
\end{remark}

In the applications the pairs $(M_i,q_i)$ are chosen as follows. A rational number is taken
strictly between the rotation numbers of two inner classes of a ring of the first chart;
by the continuity of the rotation number it is the rotation number $M_1/q_1$ of an inner
class, and we may take an interior class of its plateau
\textup{(}Proposition~\ref{prop:tw-plateau}\textup{)}. The pair $(M_2,q_2)$ is then
defined by \eqref{eq:common-windings}, and it must be checked that $M_2/q_2$ is the
rotation number of an inner class of a ring of the second chart. The two anchors are the
candidates $\gamma_1$, $\gamma_2$.

\begin{corollary}[joining the chains]\label{cor:common-chain}
In the situation of Proposition~\ref{prop:common} let\/ $\Reg$ satisfy the periodic
exclusions, let $\gamma_i$ be the anchor of an inner class of a ring\/ $\fA_i$ of the
$i$-th chart, and suppose that each of the two rings has a passage, for an interval\/
$\mathsf C_i$ of classes containing this class, which satisfies the hypotheses of
Theorem~\ref{thm:ps-links}. Then every anchor of an interior class of a rational plateau
in\/ $\mathsf C_1$ is joined by a chain in $\Reg$ to every anchor of such a class in\/
$\mathsf C_2$, and conversely.
\end{corollary}

\begin{proof}
By Corollary~\ref{cor:ps-chain} there are chains from the given anchor of the first chart
to $\gamma_1$ and from $\gamma_2$ to the given anchor of the second chart, and
$\gamma_1=\gamma_2$. The concatenation of two chains with a common end is a chain.
\end{proof}

\subsection{Two charts with one clock}\label{ss:common-clock}
We record the situation in which the two rings are subsets of one section. Let two twist
charts in $\Reg$ be given, possibly on restricted charts, whose times are proportional to
the angle of one clock chart, so that the sections $s=0$ of the two graphs are parts of one
section of the level, on which the two steps are the same return map. We say that a ring\/
$\fA_2$ of the second chart \emph{lies in the first chart} if the image of its suspension
is contained in the image of the graph of the first chart over\/ $\mathsf P_1''$. Then
there is a map
\[
 \tau:\fA_2\to\T\times\mathsf P_1'' ,
\]
which sends a point to the coordinates in the first chart of the same point of the level;
it is an embedding of class $C^1$ and conjugates the steps: $\tau\circ f_2=f_1\circ\tau$.
By \eqref{eq:ring-forms}, restricted to the section,
\begin{equation}\label{eq:common-area}
 \tau^*\bigl(dp_1\wedge da_1\bigr)=\frac{\mu_1}{\mu_2}\,dp_2\wedge da_2 .
\end{equation}

\begin{lemma}\label{lem:common-inside}
In this situation suppose that the two edges of\/ $\fA_2$ are mapped by $\tau$ to graphs
over the angle $a_1$. Then:
\begin{enumerate}[label=\textup{(\alph*)},leftmargin=*]
\item there are $\varepsilon_\tau=\pm1$ and an integer $k_\tau$ such that $\tau$ maps every
orbit of $f_2$ in\/ $\fA_2$ with a rotation number $\rot_2$ to an orbit of $f_1$ with the
rotation number $\varepsilon_\tau\rot_2+k_\tau$, and a periodic orbit of type $(M,q)$ to a
periodic orbit of type $(\varepsilon_\tau M+k_\tau q,\,q)$;
\item $\mu_1\mu_2>0$;
\item let both charts be of class $C^k$, $k\ge k_{\mathrm K}$, in the situation of
Lemma~\ref{lem:ring-gf} and of Theorem~\ref{thm:ring-kam} with $\epsilon\le\frac14\delta_g$,
as in Proposition~\ref{prop:ring-classes}, let\/ $\Reg$ satisfy the periodic exclusions,
and let $M/q$ be a rational number in
lowest terms which lies strictly between the rotation numbers of the two edges of\/
$\fA_2$, is the rotation number of a $\frac12\delta_g$-inner class of\/ $\fA_2$, and such
that $(\varepsilon_\tau M+k_\tau q)/q$ is the rotation number of a
$\frac12\delta_g$-inner class of a ring\/ $\fA_1$ of the first chart, with the gap
conditions \eqref{eq:ring-gap} for both rings. Then the minimizing cycle of type $(M,q)$ of
the second chart and the minimizing cycle of type $(\varepsilon_\tau M+k_\tau q,q)$ of the
first chart coincide.
\end{enumerate}
\end{lemma}

\input{figures/fig-ring-inside}

\begin{proof}
(a) The image $\tau(\fA_2)$ is the closed annulus between the two graphs
\textup{(}Figure~\ref{fig:ring-inside}\textup{)}. Let
$\varepsilon_\tau$ be the degree of the map of the circles induced by $\tau$ on an edge;
it is $\pm1$, because $\tau$ is an embedding of an annulus onto an annulus. Let
$\tilde\tau$ be a lift of $\tau$ to the universal coverings. The function
$a_1\circ\tilde\tau-\varepsilon_\tau a_2$ is periodic, hence bounded. Both
$\tilde\tau\circ f_2$ and $f_1\circ\tilde\tau$, with the lifts of the steps fixed in
Section~\ref{ss:ring-step}, are lifts of one map of the connected set\/ $\fA_2$; hence
there is an integer $k_\tau$ with $f_1\circ\tilde\tau=\tilde\tau\circ f_2+(k_\tau,0)$.
Therefore along an orbit the displacement of $a_1$ during $i$ steps of $f_1$ is
$\varepsilon_\tau$ times the displacement of $a_2$ during $i$ steps of $f_2$, plus
$i\,k_\tau$, plus a bounded term. This gives the rule for the rotation numbers and for the
types.

(b) The rotation numbers of the two edges in the second chart are different, as those of
two circles of Theorem~\ref{thm:ring-kam} with different centres, and the upper edge has
the larger one, by Lemma~\ref{lem:tw-between}(a). By (a) their images have in the first
chart the rotation numbers $\varepsilon_\tau\rot_2+k_\tau$. If $\varepsilon_\tau=1$, the
image of the lower edge has the smaller rotation number; the two images are disjoint
invariant graphs of the first chart, so by Lemma~\ref{lem:tw-between}(a) the image of the
lower edge lies below the image of the upper one. Thus $\tau$ preserves the direction of
the angle and the order of the edges, hence the orientation. If $\varepsilon_\tau=-1$,
the image of the lower edge has the larger rotation number and lies above the other one:
$\tau$ reverses the direction of the angle and the order of the edges, and again preserves
the orientation. By \eqref{eq:common-area}, $\mu_1/\mu_2>0$.

(c) Let $\gamma_2$ be the minimizing cycle of type $(M,q)$ of the second chart and
$\gamma_1$ that of type $(M_1,q)$, $M_1=\varepsilon_\tau M+k_\tau q$, of the first one;
they are well defined and correspond to orbits in the interiors of the rings by
Proposition~\ref{prop:ring-classes}. The orbit of $\gamma_2$ lies in\/ $\fA_2$, by
Lemma~\ref{lem:tw-between}(b); by (a) its image under $\tau$ is a periodic orbit of $f_1$
of type $(M_1,q)$ in\/ $\T\times\mathsf P_1''$. The orbit of $\gamma_1$ lies in
$\tau(\fA_2)$: otherwise it would lie on one side of one of the two invariant graphs which
bound this annulus, and by Lemma~\ref{lem:tw-between}(a) its rotation number $M_1/q$ would
be at least the larger, or at most the smaller, of the rotation numbers of these graphs,
while by the choice of $M/q$ it lies strictly between them. Hence $\gamma_1$ corresponds to
a periodic orbit of $f_2$ in\/ $\fA_2$, of type $(M,q)$ by (a). Both cycles are described
once by these orbits. By \eqref{eq:ring-sum} and the minimality of each cycle in its own
chart,
\[
 \mu_1\,\mathcal A(\gamma_1)\le\mu_1\,\mathcal A(\gamma_2),\qquad
 \mu_2\,\mathcal A(\gamma_2)\le\mu_2\,\mathcal A(\gamma_1).
\]
By (b) the actions are equal, and by \ref{Pe2} the cycles coincide.
\end{proof}

The hypothesis that the edges of\/ $\fA_2$ are graphs over the angle of the first chart is
verified in each application; it follows from the closeness in $C^1$ of the map $\tau$ to
an explicit map which sends graphs with small slopes to graphs. In (c) the common cycle is
an anchor of both charts as soon as each of the two plateaux contains an interior class in
the interval of classes under consideration.

\section{Ordinary edges}\label{sec:dyn-edges}

In this section the results of Sections~\ref{sec:ring}--\ref{sec:common} are applied to
the edges of a route. Near a point of an edge at which the twist does not vanish and the
edge chart of Section~\ref{sec:edges} has a small error, this chart is a twist chart; the
homoclinic loops of the strong systems, which were prepared in Part~V, give passages; and
the twist charts of neighbouring points, of two clocks, and of two descriptions of one
point have common anchors. The result is a chain along every part of an edge which
contains neither a node nor a fold point.

Throughout the section $F\in\Sect(O,\bar a)$, $E\in\cI$, a route
$\mathfrak r=\mathfrak r^\varrho$ and its regular domain $\Reg=\Reg^\varrho$ are fixed,
$(\Pi,\seg)$ is a segment of the route, $\hat\seg(E)$ its continued arc, and $l=n-2$. The
unit of action of the edge charts is $d=\sqrt\lambda$ for $n=3$ and
$d=\sqrt{\lambda\vartheta}$ for $n\ge4$.

\subsection{The twist chart of an edge}\label{ss:edges-chart}
Let $p_b$ be a point of the arc $\hat\seg(E)$, in a clock chart adapted to\/ $\Pi$. We use
the notation of Sections~\ref{ss:edge-chart} and~\ref{ss:edge-field}: the weak action
$u_b$, the weak frequency $\Omega_b$, the twist $\Omega_b'$, the strong matrix\/
$\mathsf K$ and the strong potential $V_s$ at $p_b$, and the Hamiltonian
\eqref{eq:edge-field} of the edge chart with its error $G$. By
Propositions~\ref{prop:three-edges} and~\ref{prop:higher-edges} the strong system
$(\mathsf K,V_s)$ has a saddle $\psi_\circ=\psi_\circ(p_b)$, which depends smoothly on the
point; the edge chart is taken with $\psi_*=\psi_\circ$. Its variables
\eqref{eq:edge-variables} are defined on a lift of the strong angles, and the points
$(Y,\psi)$ and $(Y+L\cdot\mathsf m,\psi+\mathsf m)$, $\mathsf m\in\Z^{l}$, of the lift
correspond to the same angles $(y,\psi)$ of the clock chart. Accordingly we regard the edge
chart as a reduced chart whose space\/ $\mathbb V$ is the product of the torus of the angles
$(y,\psi)$ and of a domain of the actions $(j,P)$, with the form
$\vartheta=j\,dY+P\cdot d\psi$, which is well defined on it because $dY=dy+L\cdot d\psi$;
on a part of the torus where a lift of $\psi$ is chosen, $(Y,\psi)$ are coordinates.

The strong systems of all the points of the arcs, in the finitely many clock charts which
cover them, and of all the energies of $\cI$ form a compact family. For $n=3$ we use also,
for every row $\kappa$, the \emph{family of the row}: the compact family of the strong
systems of the points of the arcs with the row $\kappa$; by \eqref{eq:three-Vs} it is
determined by the steps \ref{I3}--\ref{III3} and by the strength $t_\kappa$. The
thresholds of this section depend on a twist bound and on a compact family of strong
systems with their loops: for $n\ge4$ on the family of all the arcs, and for $n=3$ on the
family of the row of the arc in question. Thus for $n=3$ the thresholds of the edges of a
row do not depend on the strengths of the other rows, and they are fixed right after the
strength of this row, in the step \ref{IV3}; when the row has to be indicated, we write
$\xi_{\mathrm e}(\kappa)$, $\xi_{\mathrm e}'(\kappa)$ and $\rho_{\mathrm t}(\kappa)$ for the
numbers of Proposition~\ref{prop:edges-chart} and of Corollary~\ref{cor:edges-passage}, and
$\xi_{\mathrm e}'(\kappa)$ also for the final accuracy of
Section~\ref{ss:edges-stations}. This is what the condition \ref{O2} needs: on the senior
side of a free turn the error of the edge chart contains the strength of the junior row
\textup{(}Proposition~\ref{prop:three-edges}(c)\textup{)}, which is therefore bounded in
terms of the accuracy of the senior row.

We fix the width $\rho_{\mathrm e}\ge30$ of the edge charts so large that the loops of the
strong systems, which are specified in Section~\ref{ss:edges-passage}, lie in the set\/
$|P|\le\frac12\rho_{\mathrm e}$. For $n\ge4$ this number depends on the strong systems only.
For $n=3$ it is fixed after the step \ref{III3}, before the strengths: at a point $p_b$ of
an arc with the row $\kappa$ the strong system is the pendulum with
$\mathsf K=\cQ_{p_b}(\kappa,\kappa)/\nu(p_b)$ and the potential \eqref{eq:three-Vs}, its
loops lie in the set\/
$|P|\le2\,\bigl(t_\kappa|P_\kappa(p_b)|/|\cQ_{p_b}(\kappa,\kappa)|\bigr)^{1/2}$, and the
strengths are at most one \textup{(}step \ref{IV3}\textup{)}; so it suffices that
$\rho_{\mathrm e}^2\ge16\,|P_\kappa(p)|/|\cQ_p(\kappa,\kappa)|$ at all the points $p$ of
the arcs of all the rows $\kappa$, for all the energies of $\cI$. The width
$\rho_{\mathrm e}$ of the edge charts is not the width of the charts of the nodes
\textup{(}Section~\ref{ss:nodes-charts}\textup{)}.

\begin{definition}\label{def:edges-ordinary}
Let $b_0>0$ and $\xi>0$. A point $p_b$ of the arc is \emph{ordinary}, with the twist bound
$b_0$ and the accuracy $\xi$, if\/ $|\Omega_b'|\ge b_0$ and the edge chart at $p_b$, with
$r=k_{\mathrm K}+12$ and the width $\rho_{\mathrm e}$, has the following two properties:
its error satisfies\/ $\|G\|_{C^{r}}\le\xi$ on the set where\/
$|j|,|P|\le\rho_{\mathrm e}$ and $\psi$ lies in the $1$-neighbourhood of the loops, and its
shift of the momenta \textup{(}Lemma~\ref{lem:frozen}\textup{)} is bounded by $\xi$ in
$C^{r+1}$.
\end{definition}

By the propositions quoted above, the points of the arcs with\/ $|\Omega_b'|\ge b_0$ are
ordinary with a given accuracy $\xi$, except the parts close to the nodes, provided that
the conditions \ref{O2} hold with the threshold $\xi$ \textup{(}for $n=3$, with the
threshold of the row of the arc\textup{)}. This includes the bound for the shift of the
momenta: by Proposition~\ref{prop:edge-field} the shift is bounded by $C\,d\sigma_b$ in
$C^{r+1}$, with the constant of the bound for the error, and the bounds for the error in
Propositions~\ref{prop:three-edges} and~\ref{prop:higher-edges} are obtained from that of
Proposition~\ref{prop:edge-field} by estimating $d\sigma_b$, respectively the number
$d\sigma_b'$ of Remark~\ref{rem:edge-field}(5) when some harmonics are not removed. The
excepted parts are, for $n=3$,
the parts\/ $|u_b|<M_0\sqrt\lambda$ of the junior sides of the nodes, and for $n\ge4$ the
parts\/ $|u_b|<M_0\delta/\sqrt\vartheta$ at the old-wall nodes and\/ $|u_b|<u_\bullet$ at
the free turns.

\begin{proposition}[the twist chart of an edge]\label{prop:edges-chart}
Let $b_0>0$. There are positive numbers $\xi_{\mathrm e}$, $C$ and $\rho_{\mathrm t}$,
depending only on $b_0$ and on the compact family of the strong systems \textup{(}for
$n=3$, on the family of the row of the arc\textup{)}, such that for every ordinary point
$p_b$ with the twist bound $b_0$ and the accuracy $\xi\le\xi_{\mathrm e}$ the following
holds.
\begin{enumerate}[label=\textup{(\alph*)},leftmargin=*]
\item The edge chart at $p_b$ defines a twist chart\/ $\mathfrak T(p_b)$ of class
$C^{k_{\mathrm K}+7}$ in $\Reg$, with the step $d$, the interval\/
$\mathsf P=(-15,15)$, the sign $\sigma=\sign\Omega_b'$, the constant $c_\Xi=d$, and
\[
 \mathsf h(p)=\frac{\Omega_b}{d}\,p+\tfrac12\,|\Omega_b'|\,p^2,\qquad
 \sup_s\|g(s,\cdot)\|_{C^{k_{\mathrm K}+7}}\le C\xi .
\]
Its tube contains the set\/ $|j|<14$, $|\psi-\psi_\circ|+|P|<\rho_{\mathrm t}$ of the edge
chart, and the coordinates on the graph satisfy\/ $|a-Y|+|p-\sigma j|\le C\xi$,
$|\psi-\psi_\circ|+|P|\le C\xi$. Lemma~\ref{lem:ring-gf} is applied to this chart with\/
$\mathsf P'=(-13,13)$, $\mathsf P''=(-11,11)$ and $p_0=0$.
\item The frame of\/ $\mathfrak T(p_b)$ is the pair of the vectors $w_a,w_s\in\Z^n$ which
are dual to the rows $k_m$, $k_n$ of the weak angle and of the clock: $k_m\cdot w_a=1$,
$k_n\cdot w_s=1$, and all the other products of $w_a$, $w_s$ with the rows of the clock
chart vanish.
\item There is a ring\/ $\fA(p_b)$ of\/ $\mathfrak T(p_b)$ whose edges are circles of
Theorem~\ref{thm:ring-kam} with centres in $[-\frac{21}4,-\frac{19}4]$ and
$[\frac{19}4,\frac{21}4]$ and with $\epsilon\le\frac18$. The classes of the interval
$[-3,3]$ are $\frac12$-inner classes of this ring, the gap condition
\eqref{eq:ring-gap} holds with $\delta_g=1$, and
\begin{equation}\label{eq:edges-rot}
 \bigl|\rot(c)-\Omega_b-d\,|\Omega_b'|\,c\bigr|\le\tfrac18\,d\,b_0\qquad(|c|\le3).
\end{equation}
\end{enumerate}
\end{proposition}

\begin{proof}
(a) The Hamiltonian \eqref{eq:edge-field} has the form required in
Proposition~\ref{prop:ring-normal}, with $J=j$,
$\mathsf h_0(j)=\frac{\Omega_b}dj+\frac12\Omega_b'j^2$, $\zeta=(\psi-\psi_\circ,P)$,
$N=\frac12P\cdot\mathsf KP+V_s(\psi)-V_s(\psi_\circ)$, $\mathsf P_0=(-20,20)$,
$\mathsf P_1=(-15,15)$, and with the hyperbolic operator of the saddle, as in the proof of
Proposition~\ref{prop:edge-graph}; the twist bounds are $b_0$ and an upper bound $b_1$ for
$|\Omega'|$ on the arcs. The constants, among them the radius $\rho_{\mathrm t}$ of the
tube, are uniform, because the strong systems in question form a compact family and
Theorem~\ref{thm:hyp} admits a deviation of the linear part. The chart
is a reduced chart: by \eqref{eq:edge-form} and by the identities of
Lemmas~\ref{lem:rescaling} and~\ref{lem:frozen}, the action form $\lambda$ is $d$ times
the form $j\,dY+P\cdot d\psi-K\,ds$, up to a form with constant coefficients and an exact
form, and $s=d\,t$ increases along the flow, since $t$ is the angle of the clock. The map\/
$\Xi$ is injective on the domain in question, which lies in a lift of the strong angles
near the saddle. With $r=k_{\mathrm K}+12$ the proposition gives the class
$C^{r+1-6}$; we have used that the hypothesis \ref{P3} requires $r'+6$ derivatives for a
chart of class $C^{r'+1}$.

(b) The time $s$ is proportional to the angle of the clock, and $a$ differs from the weak
angle $y$ by a function which is single-valued on the graph: $Y-y=L\cdot(\psi-\psi_\circ)$
on a lift on which $\psi$ stays near the saddle. Hence the circle of $a$ has the winding
of the circle of $y$ with the other angles of the clock chart fixed, and the circle of $s$
that of the circle of the clock.

(c) We apply Theorem~\ref{thm:ring-kam} twice, with $p_1=p_2=-5$ and with $p_1=p_2=5$,
with $\varrho=\frac14$, with the twist bounds $b_0,b_1$, with $\gamma_{\mathrm K}=\frac12$
and $\epsilon=\frac18$; its threshold bounds $\xi_{\mathrm e}$. Each of the two sets of
centres lies in the corresponding interval of the statement, of length $\frac12$, and has
measure at least $\frac14$; in particular it is not empty. The classes of $[-3,3]$ are at a
distance at least $\frac74$ from the centres of the edges, and \eqref{eq:ring-gap} with
$\delta_g=1$ is a smallness condition on $\xi$. Finally \eqref{eq:edges-rot} is
Proposition~\ref{prop:ring-classes}(b) with $\mathsf h'(c)=\Omega_b/d+|\Omega_b'|c$, for
small $\xi$.
\end{proof}

The ring\/ $\fA(p_b)$ is not unique; any ring as in (c) is called a \emph{station ring} \textup{(}Figure~\ref{fig:stations}(a)\textup{)}.

\subsection{Passages for a product system}\label{ss:edges-passage}
The passages of the edges are obtained from the following general statement, which is
used again for the strips of Section~\ref{ss:nodes-strip}. It concerns a twist chart whose
unperturbed part is the product of an integrable pair and of an autonomous system with a
homoclinic loop.

\begin{proposition}[a passage for a product system]\label{prop:edges-passage}
In the situation of Proposition~\ref{prop:ring-normal} let\/
$\mathbb S\subset\R^{2(m-1)}$ be an open set which contains the ball\/ $|\zeta|<3\rho_1$,
let $N=N(\zeta)$ be a function of class $C^{r+6}$ on\/ $\mathbb S$, and let
\[
 \varpi:\T\times\mathsf P_0\times\mathbb S\to\mathbb V
\]
be a local diffeomorphism which is the identity on the set\/ $|\zeta|<3\rho_1$, such that
$\varpi^*\vartheta=J\,dY+P\cdot dx$, the product of the image of\/ $\varpi$ with $\R/d\Z$
lies in\/ $\widetilde{\mathcal V}$, and
\[
 \mathcal K\circ\varpi=\mathsf h_0(J)+N(\zeta)+G(s,Y,J,\zeta) .
\]
Let $\zeta_0(t)$, $t\in\R$, be a solution of the Hamiltonian system of $N$ in\/
$\mathbb S$, not constant, such that:
\begin{enumerate}[label=\textup{(\roman*)},leftmargin=*]
\item $\zeta_0(t)\to0$ as $t\to-\infty$ and $\zeta_0(t)\to\zeta_+$ as $t\to+\infty$, where
the ball of radius $3\rho_1$ around $\zeta_+$ lies in\/ $\mathbb S$ and, for\/
$|\zeta|<3\rho_1$, $N(\zeta_++\zeta)=N(\zeta)$ and\/
$\varpi(Y,J,\zeta_++\zeta)=(Y+\theta_+,J,\zeta)$ with a constant $\theta_+$
\textup{(}for $\zeta_+=0$ this holds with $\theta_+=0$\textup{)};
\item the unstable manifold of the equilibrium $0$ and the stable manifold of the
equilibrium $\zeta_+$ intersect along $\zeta_0$ transversally in the level of $N$: the
intersection of their tangent spaces at $\zeta_0(0)$ is the line of the field;
\item every point of the loop has a neighbourhood $B\subset\mathbb S$ such that\/ $\varpi$
is injective on\/ $\T\times\mathsf P_0\times B$.
\end{enumerate}
Thus in the space\/ $\mathbb V$ the loop leaves the graph and returns to it, with the
angle shifted by $\theta_+$. Let\/ $\mathsf C$ be a compact interval in the interior of\/
$\sigma\mathsf P_1$, and let $\delta_r>0$. There are $r_0>0$ and $\xi_1>0$, depending on
the data of Proposition~\ref{prop:ring-normal}, on $N$, on the loop, on $\delta_r$ and on
the distance from\/ $\mathsf C$ to the complement of\/ $\sigma\mathsf P_1$, but not on the
lengths of the intervals, such that if $d\le\frac14$ and the norm of $G$ in $C^{r+6}$ on
the product of\/ $\T\times\mathsf P_0$ and of a neighbourhood of the closure of the loop is
at most $\xi_1$, then for every ring of the twist chart for which the classes of\/
$\mathsf C$ are $\frac12\delta_g$-inner, with \eqref{eq:ring-gap}, and whose edges have
their centres at a distance at least $\delta_r$ from\/ $\mathsf C$, there is a passage
for\/ $\mathsf C$ in the sense of Definition~\ref{def:ps-passage}, with
$\varrho_c=\min(1,\frac12\delta_r)$, with $j=1$, with a number $H\ge1$ which depends on
the loop, with $c_A=\frac12\mathsf t_-$, $C_A=2H\,\mathsf t_+$, with the ball of radius
$r_0$, and with
\begin{equation}\label{eq:edges-traces}
 A^n_\pm(Q,p)=Y+\theta_\pm+(nd-s)\,\mathsf h'(p)+O(\xi_1),\qquad
 \lambda^n_{\pm,z}(Q,p)=\mp z+O(|z|^2)+O(\xi_1),
\end{equation}
where $\theta_-=0$, $Q=(s,Y,z)$, and the errors $O(\xi_1)$ are bounded together with their
first derivatives in $(Y,z,p)$; here the upper signs refer to the stable side. The
solutions of \textup{(b1)} lie in the image under\/ $\varpi\times\id$ of the product of\/
$\T\times\mathsf P_0$, of a neighbourhood of the closure of the loop and of\/ $\R/d\Z$. If
the data of Proposition~\ref{prop:ring-normal} and the function $N$ depend continuously on
a parameter which ranges in a compact set, $N$ in $C^{r+6}$, and the loop is chosen
continuously, then $r_0$, $H$ and $\xi_1$ can be taken independent of the parameter.
\end{proposition}

\begin{proof}
\emph{The unperturbed sides.} We work in the coordinates $(Y,J,\zeta,s)$ of the product
of\/ $\T\times\mathsf P_0\times\mathbb S$ and of the circle of the time. Since
$\varpi^*\vartheta=J\,dY+P\cdot dx$, the map\/ $\varpi\times\id$ sends the solutions of the
Hamiltonian system of\/ $\mathsf h_0+N+G$ to solutions of the system of the chart, and on
the set\/ $|\zeta|<3\rho_1$ the two systems are the same. For $G=0$ the system is the
product of the system of\/ $\mathsf h_0(J)$ and of the system of $N$. The graph is $\{\zeta=0\}$, and the strong
unstable fibre of the point $(s,Y,J,0)$ is $\{(s,Y,J)\}\times W^u_{\mathrm{loc}}(0)$,
where $W^u_{\mathrm{loc}}(0)$ is the local unstable manifold of the equilibrium of $N$:
the solutions through its points approach the solution through $(s,Y,J,0)$ exponentially
in the past, and the fibres are characterized by this property. Similarly for the stable
fibres. The unstable side, transported by the flow, is the set of the points with
$\zeta\in W^u(0)$, and the base of such a point is the point with the same $(s,Y,J)$. Near
the points of the loop with large positive time the stable side of the graph is the set of
the points with $\zeta\in W^s(\zeta_+)$; by (i) the map\/ $\varpi$ sends the point
$(Y,J,\zeta_++\zeta)$ to the point $(Y+\theta_+,J,\zeta)$ near the graph, so their bases
have the angle $Y+\theta_+$ and the same $J$.

\emph{The section.} Since the loop is not constant, at some of its points the velocity of
one of the coordinates of $\zeta$ does not vanish. We assume that it is a position
coordinate; this is the case in all the applications below, in which
$N=\frac12P\cdot\mathsf KP+U(\psi)$ with an invertible matrix\/ $\mathsf K$, so that
$\dot\psi=\mathsf KP$ vanishes identically only on a constant solution \textup{(}if only a
momentum has a nonzero velocity, the same construction applies to a section
$\{P_1=\mathrm{const}\}$, on which $P\cdot d\psi$ differs from $P_\perp\cdot d\psi_\perp$
by an exact form\textup{)}. After a permutation of the positions we may assume that this
coordinate is the first one, $\psi_1$, and that the point is $\zeta^\times=\zeta_0(0)$.
Let\/ $\mathcal S$ be the image under\/ $\varpi\times\id$ of the
set of the points with $\psi_1=\psi_1(\zeta^\times)$ and with $\zeta$ in a small
neighbourhood of $\zeta^\times$; by (iii) it is an embedded hypersurface, and it is
transversal to the vector field for small $G$. The restriction of
the form $\vartheta-\mathcal K\,ds$ to\/ $\mathcal S$ is
$J\,dY+P_\perp\cdot d\psi_\perp-\mathcal K\,ds$, where $\perp$ refers to the remaining
$m-2$ strong pairs. The functions $s,Y,\psi_\perp,J,P_\perp$ and $\mathcal K$ are
coordinates on\/ $\mathcal S$, because
$\partial\mathcal K/\partial P_1=\dot\psi_1\ne0$. The sets
$\mathfrak u=W^u(0)\cap\{\psi_1=\psi_1(\zeta^\times)\}$ and
$\mathfrak s=W^s(\zeta_+)\cap\{\psi_1=\psi_1(\zeta^\times)\}$ are, near $\zeta^\times$,
manifolds of dimension $m-2$ in the level $\{N=0\}$; their projections to the space of
$(\psi_\perp,P_\perp)$ are Lagrangian, since the unstable and stable manifolds are
Lagrangian and the form $dP\wedge d\psi$ restricted to the section of the level is
$dP_\perp\wedge d\psi_\perp$; and these projections are transverse at the image of
$\zeta^\times$ by (ii), because the line of the field is not tangent to the section. For
two transverse Lagrangian subspaces there are linear coordinates $(z,R)$, centred at the
image of $\zeta^\times$, with $\sigma\,dP_\perp\wedge d\psi_\perp=dR\wedge dz$, in which
the first subspace is $\{R=z\}$ and the second $\{R=-z\}$. Hence
$\mathfrak u=\{R=z+O(|z|^2)\}$ and $\mathfrak s=\{R=-z+O(|z|^2)\}$ for\/ $|z|\le r_0$, if
$r_0$ is small. We put $Q=(s,Y,z)$ and $\lambda=(-\sigma\mathcal K,\sigma J,R)$; then
$\sigma(\vartheta-\mathcal K\,ds)$ restricted to\/ $\mathcal S$ is $\lambda\cdot dQ$ plus an
exact form, which is (a) of Definition~\ref{def:ps-passage} with $j=1$.

\emph{The unperturbed traces.} For $G=0$ the trace of the unstable side is the set of the
points of\/ $\mathcal S$ with $(\psi_\perp,P_\perp)\in\mathfrak u$, with arbitrary $s$, $Y$,
$J$ and with $N=0$. The label of such a point read at the index $n$ is obtained from its
base $(s,Y,J)$ by the flow of\/ $\mathsf h_0$ during the time $nd-s$: its momentum is
$p=\sigma J$ and its angle is $Y+(nd-s)\mathsf h_0'(J)=Y+(nd-s)\mathsf h'(p)$. For the
stable side the angle is $Y+\theta_++(nd-s)\mathsf h'(p)$. Thus for $G=0$ the traces are
parametrized by $(Q,p)$ as in \eqref{eq:edges-traces} without the error terms, with the
components $\lambda_Y=p$ and $\lambda_s=-\sigma\mathsf h_0(\sigma p)$. The points of the traces are
reached from the local fibres, and reach them, in a bounded time along solutions close to
the loop, where we use the parts of the fibres with the fibre coordinate less than
$r_f/(2C_f)$, as required in (b1); let $\tau_{\max}$ be a bound for this time and
$H=\tau_{\max}+1$, so that \eqref{eq:ps-H} holds. The loop, the time $\tau_{\max}$ and the
traces do not depend on $J$, which is the reason of the uniformity with respect to the
lengths of the intervals. The derivative of the angle with respect to $p$ is
$(nd-s)\,\mathsf h''(p)$; for the admissible indices $nd-s$ lies within $2d\le\frac12$ of
$-H$ for the unstable side and of $H$ for the stable one, which gives (b3) with a
margin. On the sphere\/ $|z|=r_0$ the
difference of the components $\lambda_z$ of the two traces has the scalar product with $z$
equal to $2r_0^2+O(r_0^3)$, which is positive for small $r_0$; this is (c).

\emph{The perturbation.} For small $G$ the fibres of the twist chart are close in $C^1$ to
those of the unperturbed system: in the proof of Theorem~\ref{thm:hyp} the perturbation
enters with a parameter, and by Theorem~\ref{thm:fibres} and
Remark~\ref{rem:graph-parameters} the fibres are of class $C^1$ in the point and in the
parameter. The flow during a bounded time, the section and the coordinates on it depend
on $G$ continuously in $C^1$. Hence the transported sides meet\/ $\mathcal S$ along
manifolds which are close in $C^1$ to the unperturbed traces, and by the implicit function
theorem they are parametrized by $(Q,p)$, where $p$ is the momentum of the label read at
the index $n$; the labels are obtained from the bases by the flow of the restricted system
during a time at most $H+1$, which differs from the flow of\/ $\mathsf h$ by $O(\xi_1)$ in
$C^1$ by Lemma~\ref{lem:ring-gf}(a) and the equations in variations. This gives
\eqref{eq:edges-traces} and (b1), (b3), (c) for small $\xi_1$. The relations (b2) hold by
the definition of the labels and by the periodicity of the system in $s$ and in $Y$; the
maps are well defined for all $Y\in\R$ and $s\in\R$, and for $p\in\mathsf P_{\mathsf C}$,
$\varrho_c=\min(1,\frac12\delta_r)$; the closure of\/ $\mathsf P_{\mathsf C}$ lies in
$(p_-,p_+)$, because the centres $p_\pm$ of the edges of the ring are at a distance at
least $\delta_r>\varrho_c$ from\/ $\mathsf C$. Finally (d) holds for small $\xi_1$ by
Lemma~\ref{lem:ps-slope}, applied with its parameter $T$ so large that
$4/(T\mathsf t_-)\le\min(\varrho_c,1/(4C_A))$; this $T$ depends only on $\delta_r$, on
$\mathsf t_\pm$ and on the loop, through $H$, and the condition $\epsilon_g\le\epsilon_T$ of
that lemma is a smallness condition on $\xi_1$.

\emph{Uniformity.} When the data of Proposition~\ref{prop:ring-normal}, the function $N$
and the loop vary continuously, all the choices of the proof can be made locally
uniformly: the unstable and the stable manifolds of the hyperbolic equilibria vary
continuously in $C^1$ on compact parts, the transversality (ii) is an open condition, so
the point $\zeta^\times$, the coordinates $(z,R)$, the radius $r_0$ and the time
$\tau_{\max}$ can be kept on a neighbourhood of every value of the parameter; the numbers
of Proposition~\ref{prop:ring-normal} are uniform for a small deviation of the linear part
\textup{(}Theorem~\ref{thm:hyp}\textup{)}, and the threshold given by the implicit function
theorem in the last step is locally uniform as well. A finite covering of the compact set
of the parameters gives the last assertion.
\end{proof}

We apply the proposition to an edge. For $n=3$ the strong system is the pendulum with the
potential \eqref{eq:three-Vs}; its saddle $\psi=0$ has the two separatrices, on which
$\psi$ increases, respectively decreases, by one, and for a system with one degree of
freedom the transversality in the level holds trivially. For $n\ge4$ the arcs are covered
by finitely many intervals with loop families
\textup{(}Proposition~\ref{prop:higher-edges}(a), Definition~\ref{def:ep-loops}\textup{)}.
In both cases a loop of the strong system at a point $p_b$ leads from the saddle
$\psi_\circ$ to a point $\psi_\circ+\mathsf m$ with an integer vector\/ $\mathsf m$, the
\emph{winding} of the loop, possibly zero. The edge chart satisfies the hypotheses of the
proposition with $\zeta=(\psi-\psi_\circ,P)$ on the lift of the strong angles, with\/
$\mathbb S$ a neighbourhood of the loop, and with the map\/ $\varpi$ which sends
$(Y,j,\psi,P)$ to the point of\/ $\mathbb V$ with the angles
$y=Y-L\cdot(\psi-\psi_\circ)$ and $\psi$ modulo one. By \eqref{eq:edge-variables} the
condition (i) holds with $\zeta_+=(\mathsf m,0)$ and $\theta_+=-L\cdot\mathsf m$, and (iii)
holds because two points of the lift with the same image differ by an integer vector.

\begin{corollary}[passages on an edge]\label{cor:edges-passage}
There are $r_0>0$ and $\xi_{\mathrm e}'\in(0,\xi_{\mathrm e}]$, depending only on $b_0$ and
on the compact family of the strong systems with their loops \textup{(}for $n=3$, on the
family of the row of the arc\textup{)}, such that for every ordinary
point $p_b$ with the twist bound $b_0$ and an accuracy $\xi\le\xi_{\mathrm e}'$, every
station ring\/ $\fA(p_b)$ and every loop of the strong system at $p_b$ which belongs to
one of the loop families, there is a passage of\/ $\mathfrak T(p_b)$ for the interval\/
$\mathsf C=[-2,2]$, with $j=1$ and with the ball of radius $r_0$ in $\R^{n-3}$. Its section
lies in the middle of the loop, and the solutions of\/ \textup{(b1)}, as well as the
tails of their bases, are mapped by the chart into $\Reg$.
\end{corollary}

\begin{proof}
The hypotheses of Proposition~\ref{prop:edges-passage} hold with\/ $\mathbb S$ the
$1$-neighbourhood of the loop in the space of the lifted variables
$\zeta=(\psi-\psi_\circ,P)$; its image lies in the domain of the chart by the choice of the
width $\rho_{\mathrm e}$. The centres of the edges of a station ring are at a distance at
least $\frac{11}4$ from\/ $\mathsf C=[-2,2]$, so we take $\delta_r=2$. The thresholds are
uniform by the compactness of the family of the strong systems, by the continuity of the
loop families and by the last assertion of Proposition~\ref{prop:edges-passage}. The
images of the solutions
lie over a neighbourhood of $p_b$ of radius of order $d$ in the space of the actions,
hence in $\Reg$.
\end{proof}

For such a passage the exclusions \ref{M1}--\ref{M4}, \ref{K1}, \ref{K2} are conditions on
the level $\Lambda_{F,E}$. We note that for $n=3$ the ball is a point, $Q=(s,Y)$, and no
boundary condition is involved.

\subsection{Stations}\label{ss:edges-stations}
From now on the twist bound $b_0$ is fixed. It is the minimum of the twist $|\Omega'|$,
computed in the finitely many clock charts of a fixed family which covers the arcs and in
which the stations are taken, over the points of the continued segments of the routes
outside fixed neighbourhoods of the fold points, for the energies of a fixed compact
interval; this family, these neighbourhoods and this interval are determined by the routes
\textup{(}condition \ref{O7} of Section~\ref{ss:fo-order}\textup{)}, and for a route without
fold points the minimum is taken over all the points of its continued segments. It is positive, because
the twist vanishes only at the fold points, and it is known after the routes, before the
strengths. The accuracy is from now on the \emph{final accuracy} $\xi_{\mathrm e}'$: the
number of Corollary~\ref{cor:edges-passage}, decreased as required in
Propositions~\ref{prop:edges-neighbours} and~\ref{prop:edges-clock} below and, for $n=3$
at the senior row of a free turn, in Proposition~\ref{prop:nodes-senior}. These decreases
depend only on $b_0$, on the compact family of the strong systems with their loops, on the
finitely many matrices $(c_{ij})$ which relate the clock charts of the arcs and, in the
last case, on the strip of the node, which is determined by the data of the senior row.
So for $n=3$ the final accuracy $\xi_{\mathrm e}'(\kappa)$ of the row $\kappa$ is fixed
right after the strength $t_\kappa$, and it is this number which the conditions \ref{O2}
use. Inside the neighbourhoods of the fold points the statements of this section are used
in Part~VII with a second, smaller twist bound and the corresponding accuracy; this is
possible because the statements are proved for an arbitrary twist bound and each of them
concerns one station or two neighbouring stations.

\begin{definition}\label{def:edges-station}
A \emph{station} of the route is an ordinary point $p_b$ of an arc $\hat\seg(E)$, with the
twist bound $b_0$ and the final accuracy $\xi_{\mathrm e}'$ \textup{(}for $n=3$, the final
accuracy $\xi_{\mathrm e}'(\kappa)$ of the row $\kappa$ of the arc\textup{)}, together with
a clock chart adapted to\/ $\Pi$, the twist chart\/ $\mathfrak T(p_b)$ and a station ring\/
$\fA(p_b)$. If\/
$\Reg$ satisfies \ref{Pe1} and \ref{Pe2}, the \emph{anchors of the station} are the
anchors of the interior classes of the rational plateaux which lie in the interval
$[-2,2]$; they are hyperbolic cycles in $\Reg$
\textup{(}Proposition~\ref{prop:ring-classes}\textup{)}.
\end{definition}

A station has anchors: the rotation number is not constant on $[-2,2]$ by
\eqref{eq:edges-rot}, so this interval contains interior classes of rational plateaux by
Proposition~\ref{prop:tw-density}. The cycle of an anchor lies over the
$Cd$-neighbourhood of the point $p_b$ in the space of the actions. The anchors do not
depend on the choice of the station ring, by the uniqueness of the minimizing cycles.
A station, the stations along a part of an edge and the rotation numbers of two neighbouring
stations are shown in Figure~\ref{fig:stations}.

\input{figures/fig-stations}

\begin{lemma}[two charts with one clock]\label{lem:edges-transition}
Let $p_b$, $p_b'$ be two points of one arc with\/ $|u_b'-u_b|\le d$, with edge charts in
the same clock chart, possibly with different lists of the harmonics removed by the shifts
of the momenta, such that both are ordinary with the accuracy $\xi_{\mathrm e}'$. The
transition from the coordinates $(Y',j',\psi,P')$ of the second chart to the coordinates
$(Y,j,\psi,P)$ of the first one is defined for\/ $|j'|\le10$, $|P'|\le\rho_{\mathrm e}/2$,
and
\[
 j=j'+\frac{u_b'-u_b}{d}+\varrho_1,\qquad P=P'+\varrho_2,\qquad Y=Y'+c_Y+\varrho_3,
\]
where $c_Y$ is a constant and the functions $\varrho_i$ are bounded together with their
derivatives of the first order by $C(d+\xi_{\mathrm e}')$.
\end{lemma}

\begin{proof}
Before the shifts of the momenta the two charts are given by \eqref{eq:edge-variables}
with the centres $u_b$, $u_b'$. Since $v_b'=v_h(u_b')=v_b+L(u_b'-u_b)+O(d^2)$ and
$L'=L+O(d)$, we get $j=j'+(u_b'-u_b)/d$ and
$P=P'+O(d)(1+|j'|)$, and
$Y'-Y=(L'-L)\cdot(\psi-\psi_\circ)+L'\cdot(\psi_\circ-\psi_\circ')$, where the second term
is a constant and the first is $O(d)$ on the bounded set of the lifted strong angles which
is used. The shifts of the momenta of Lemma~\ref{lem:frozen} do not change the angles,
and in each chart they are bounded by $\xi_{\mathrm e}'$ in $C^{r+1}$, because the point is
ordinary \textup{(}Definition~\ref{def:edges-ordinary}\textup{)}.
\end{proof}

\begin{proposition}[neighbouring stations]\label{prop:edges-neighbours}
Let\/ $\Reg$ satisfy the periodic exclusions, and let two stations be given as in
Lemma~\ref{lem:edges-transition}, where $\xi_{\mathrm e}'$ and the bound for $d$ are
decreased if necessary, depending on $b_0$ and on the strong systems only \textup{(}for
$n=3$, on those of the row of the arc\textup{)}. Then the two stations have a common anchor.
\end{proposition}

\begin{proof}
We verify the hypotheses of Lemma~\ref{lem:common-inside} for the first chart\/
$\mathfrak T(p_b)$ and the ring\/ $\fA_2=\fA(p_b')$ of the second. The frames coincide by
Proposition~\ref{prop:edges-chart}(b), and the multipliers $1/(d\sigma)$ have the same
sign, because the twist does not vanish between the two points.

The suspension of\/ $\fA_2$ is an invariant set of the second chart in which\/
$|p'|\le\frac{21}4+\frac18$, and by Proposition~\ref{prop:edges-chart}(a) its points
satisfy\/ $|j'|\le6$ and\/ $|\psi-\psi_\circ'|+|P'|\le C\xi_{\mathrm e}'$. By
Lemma~\ref{lem:edges-transition} and $|\psi_\circ'-\psi_\circ|\le Cd$, in the first chart
they satisfy\/ $|j|\le8$ and\/
$|\psi-\psi_\circ|+|P|\le C(d+\xi_{\mathrm e}')<\rho_{\mathrm t}$. Thus
the solutions of the first chart which correspond to the suspension stay in its tube for
all times, and by \ref{T3r} they lie on its graph, over the interval\/ $|p|\le9$. So\/
$\fA_2$ lies in the first chart. By the same lemma, in the coordinates of the first chart
the edges of\/ $\fA_2$ are graphs over the angle: they are images of graphs with slopes at
most $\frac18$ under a map which differs from a translation by $C(d+\xi_{\mathrm e}')$ in
$C^1$. For the same reason the numbers of Lemma~\ref{lem:common-inside}(a) are
$\varepsilon_\tau=1$ and $k_\tau=0$: the lifts of both steps are close to the translation
of the angle by $\Omega_b$.

By \eqref{eq:edges-rot} the rotation numbers of the classes $c\in[-2,2]$ of the first
chart cover the interval of radius $\frac{15}8d\,|\Omega_b'|$ around $\Omega_b$, and those
of the second chart the interval of radius $\frac{15}8d\,|\Omega'_{b'}|$ around
$\Omega_{b'}$, while
$|\Omega_{b'}-\Omega_b|\le d\,|\Omega_b'|+Cd^2$ and
$|\Omega'_{b'}-\Omega_b'|\le Cd$. Hence the two intervals have a common subinterval of
length at least $\frac32d\,b_0$ for small $d$
\textup{(}Figure~\ref{fig:stations}(c)\textup{)}. We choose a rational number $M/q$ in its
interior. It is the rotation number of classes in $[-2,2]$ for both charts, by the
continuity of the rotation number, and it lies strictly between the rotation numbers of
the edges of\/ $\fA_2$, which are $\Omega_{b'}\pm5d\,|\Omega'_{b'}|$ up to
$\frac14d\,|\Omega'_{b'}|$. By Lemma~\ref{lem:common-inside} the minimizing cycles of type
$(M,q)$ of the two charts coincide. In each chart the plateau of $M/q$ contains a class of
$[-2,2]$ and has a nonempty interior, so it contains interior classes in $[-2,2]$: if the
class found is an end of the plateau, the classes of the plateau close to it lie in
$(-2,2)$, because by the choice of $M/q$ strictly inside the common interval the class is
an interior point of $[-2,2]$. Thus the common cycle is an anchor of both stations.
\end{proof}

The proposition covers also two descriptions of one point, $u_b'=u_b$, which differ by the
list of the harmonics removed; this is the case at the boundaries of the zones of
Propositions~\ref{prop:three-edges} and~\ref{prop:higher-edges}.

\subsection{The change of the clock}\label{ss:edges-clock}
An arc is covered by finitely many clock charts adapted to\/ $\Pi$. Let two of them be
given, related by \eqref{eq:clock-matrix} with an integer matrix $(c_{ij})$ of
determinant $\epsilon_c=\pm1$, and let $p_b$ be a point of the arc in their common domain.
We denote the objects of the second chart by a hat, and put
$g=c_{21}\Omega_b+c_{22}>0$ \textup{(}Lemma~\ref{lem:clock-change}\textup{)}. The strong
angles of the two charts can be taken the same, because both clock charts are adapted to\/
$\Pi$; then the strong systems at $p_b$ differ by the positive factor $g$:
$\widehat{\mathsf K}=\mathsf K/g$, $\widehat V_s=V_s/g$, since they are obtained from the
same form $\cQ$ and the same resonant harmonics by the division by the speeds
$\widehat\nu=g\,\nu$ and $\nu$ of the clocks
\textup{(}Remark~\ref{rem:ep-family}\textup{(2))}. In particular the saddle is the same.

\begin{proposition}[two clocks]\label{prop:edges-clock}
Let\/ $\Reg$ satisfy the periodic exclusions, and let $p_b$ be an ordinary point for both
clock charts, with the twist bounds $b_0$ and the accuracy $\xi_{\mathrm e}'$, decreased
if necessary depending on $b_0$, on the strong systems \textup{(}for $n=3$, on those of the
row of the arc\textup{)} and on the matrix $(c_{ij})$. Then the two stations at $p_b$ have a
common anchor.
\end{proposition}

\begin{proof}
\emph{Signs and frames.} By Lemma~\ref{lem:clock-change},
$\widehat\Omega_b'=g^{-3}\,\Omega_b'$, so the twists have the same sign. Hence the two
twist charts have the same sign $\sigma$, and their multipliers $1/(d\sigma)$ coincide. By \eqref{eq:clock-matrix} and Proposition~\ref{prop:edges-chart}(b) the frames
are related by
\[
 M\,w_a+q\,w_s=\widehat M\,\widehat w_a+\widehat q\,\widehat w_s\iff
 \widehat M=c_{11}M+c_{12}q,\quad\widehat q=c_{21}M+c_{22}q ,
\]
for the windings of closed curves along which the strong angles do not wind: the numbers
$M$, $q$ are the products of the winding with the rows $k_m$, $k_n$, and the rows of the
second chart are the combinations \eqref{eq:clock-matrix} of these rows modulo the rows of
the strong angles.

\emph{Positions.} Let $\eta_c>0$ be so small that $4\eta_c\max(1,g,g^{-1})<1$. In each of
the two charts we take a ring whose edges have centres within $\frac14\eta_c$ of
$\pm2\eta_c$, with $\epsilon\le\frac14\eta_c$ in Theorem~\ref{thm:ring-kam}, which is
applied at each of the two points $\pm2\eta_c$ with $\varrho=\frac14\eta_c$ and
$\gamma_{\mathrm K}=\frac12$, and we
require \eqref{eq:edges-rot} with $\frac14\eta_c$ in place of $\frac18$; these are
smallness conditions on the accuracy. Then the classes of $[-\eta_c,\eta_c]$ are inner
classes of these rings, and every minimizing cycle of a rational rotation number of such
a class lies in the ring, so that\/ $|j|<3\eta_c$ on it, in its own chart. We compare the
coordinates of the two charts at a point of the level near $p_b$. The actions $(u,P_c)$
conjugate to the weak angle and to the clock are transformed by the matrix inverse and
transposed to $(c_{ij})$, the strong actions by the addition of a linear function of them,
and on the level $P_c-P_{c,b}=-\Omega_b\,(u-u_b)+O(d^2)$ in the region where\/
$|j|,|P|\le\rho_{\mathrm e}$, because the derivative of the level function with respect to
the strong actions vanishes on the edge. Hence, as in the proof of
Lemma~\ref{lem:clock-change},
\[
 \widehat\jmath=\frac{g}{\epsilon_c}\,j+O(d),\qquad\widehat P=P+O(d),
\]
before the shifts of the momenta, which change these relations by at most
$C\xi_{\mathrm e}'$. Indeed, an increment of the actions of order $d$ is the sum of a
vector tangent to the edge and of a strong deviation; the tangent of the edge in the
space of the actions does not depend on the chart, and the strong deviation is the same
vector in both charts, the strong angles being common. Thus a cycle which lies on the
graph of the first chart with\/ $|j|<3\eta_c$ satisfies in the second chart
$|\widehat\jmath|<3\eta_cg+C(d+\xi_{\mathrm e}')<1$ and
$|\psi-\psi_\circ|+|\widehat P|\le C(d+\xi_{\mathrm e}')<\rho_{\mathrm t}$ at all its points.
The tube of the second chart is the product of a set of the level by the circle of the
clock, so the cycle corresponds to a closed solution in this tube, and by \ref{T3r} it
lies on the graph of the second chart, over\/ $|\widehat p|<1$. The same holds with the
two charts exchanged.

\emph{The candidates.} We take a rational number $M/q$ in lowest terms so close to
$\Omega_b$ that it is the rotation number of a class in $(-\eta_c,\eta_c)$ of the first
chart, that the number
$\widehat M/\widehat q=(c_{11}M+c_{12}q)/(c_{21}M+c_{22}q)$ is the rotation number of a
class in $(-\eta_c,\eta_c)$ of the second chart, and that $\widehat q>0$; this is
possible, because the map $\Omega\mapsto(c_{11}\Omega+c_{12})/(c_{21}\Omega+c_{22})$ sends
$\Omega_b$ to $\widehat\Omega_b$ and is continuous, and $g>0$. The pair
$(\widehat M,\widehat q)$ is coprime, the matrix being unimodular. Let $\gamma$ and
$\widehat\gamma$ be the minimizing cycles of the types $(M,q)$ and
$(\widehat M,\widehat q)$ of the two charts. By the preceding step each of them lies on
the graph of the other chart, and \eqref{eq:common-windings} holds. By
Proposition~\ref{prop:common} they coincide, and as in the proof of
Proposition~\ref{prop:edges-neighbours} the common cycle is an anchor of an interior class
of a plateau in each chart, with a class in $(-\eta_c,\eta_c)\subset[-2,2]$.
\end{proof}

\subsection{The chain along a part of an edge}\label{ss:edges-chain}

\begin{theorem}[chains along an edge]\label{thm:edges-chain}
Let\/ $\mathfrak e$ be a connected part of an arc $\hat\seg(E)$ all of whose points are
ordinary, with the twist bound $b_0$ and the accuracy $\xi_{\mathrm e}'$, and let two
stations with points in\/ $\mathfrak e$ be given. Let $p_0,\dots,p_N$ be points of\/
$\mathfrak e$, from the point of the first station to that of the second, such that two
consecutive points either lie in one clock chart and their weak actions differ by at most
$d$, or coincide and are taken with two different clock charts; let a station at every
point $p_i$ be given, the two given ones at the ends, and for each of these stations a
passage of Corollary~\ref{cor:edges-passage}. If\/ $\Reg$ satisfies the periodic
exclusions and each of these passages satisfies \ref{M1}--\ref{M4}, \ref{K1}, \ref{K2},
then every anchor of the first given station is joined to every anchor of the second one
by a chain in $\Reg$. Such points, stations and passages exist.
\end{theorem}

\begin{proof}
The part of\/ $\mathfrak e$ between the two points is compact and is covered by finitely
many clock charts, so points $p_0,\dots,p_N$ as in the statement exist; at every point
there are stations, and for each station and each of the loops of the strong system there
is a passage of Corollary~\ref{cor:edges-passage}. Let such points, stations and passages
be given. By Corollary~\ref{cor:ps-chain} any two anchors of one station are joined by a
chain. By Propositions~\ref{prop:edges-neighbours} and~\ref{prop:edges-clock} two
consecutive stations have a common anchor \textup{(}Figure~\ref{fig:stations}(b)\textup{)}. The concatenation of the chains is the
required chain.
\end{proof}

The number of the stations of the proof is of order $1/d$ and tends to infinity as the
amplitude of the perturbation tends to zero. This does not affect the thresholds: they
were fixed for single charts and for pairs of neighbouring charts, and nothing is
accumulated along the chain, because consecutive stations share a cycle and not an
approximation to one.

\section{Families, arrows and strips}\label{sec:dyn-models}

At a node the system is described by a chart which has one of the models of Part~IV. The
models have families of hyperbolic cycles with transverse homoclinic orbits, transverse
connections between cycles of different families, and an invariant cylinder along the old
saddle. In this section we transfer these three structures to the system on the level:
a family gives a chain of anchors \textup{(}Proposition~\ref{prop:models-family}\textup{)},
a connection gives a link between anchors of the two families, an \emph{arrow}
\textup{(}Proposition~\ref{prop:models-arrow}\textup{)}, and the cylinder gives a twist
chart with a passage, a \emph{strip}
\textup{(}Proposition~\ref{prop:models-strip}\textup{)}. The statements are formulated for
an arbitrary analytic model; they are applied to the nodes of the routes in
Section~\ref{sec:dyn-nodes}.

Throughout the section $\Reg$ is an open subset of a level $\Lambda_{F,E}$, and a
\emph{model chart} is an injective reduced chart of\/ $\Reg$, or a restricted chart
\textup{(}Section~\ref{ss:ring-restricted}\textup{)}, with the space\/ $\mathbb V$ an open
subset of\/ $(\R^{m'}/\Gamma)\times\R^{m'}$, $1\le m'\le m$, with $\vartheta=J\cdot dx$,
which has a model $K_*$ with an error $\xi$ in $C^{k}$ on a set\/ $\mathbb M$, where
$k\ge k_{\mathrm K}+5$ is the class of the chart; here $K_*$ is a real-analytic function on
a neighbourhood\/
$\mathbb M_0$ of the closure of\/ $\mathbb M$. The step $d\in(0,\frac14]$ of the chart is
arbitrary. All the thresholds below depend on $K_*$ and on the objects of the model which
are named, and not on the chart or on the level; they do not depend on $d$ either, except
that an arrow \textup{(}Section~\ref{ss:models-arrow}\textup{)} requires $d$ to be smaller
than a bound which depends on the same objects.

\subsection{The passage near a family}\label{ss:models-passage}
Let $\gamma(\mathcal E)$, $\mathcal E\in\mathsf I$, be an analytic family of simple cycles
of $K_*$ in\/ $\mathbb M$, hyperbolic in their levels and without negative real
multipliers, with a twist, as in Section~\ref{ss:ring-family}, and let $\mathcal C$ be its
cylinder. We write
$W^u(\mathcal C)$ and $W^s(\mathcal C)$ for the unions of the unstable, respectively
stable, manifolds of the cycles of the family; they are immersed submanifolds of
dimension $m'+1$.

\begin{lemma}\label{lem:models-transverse}
Let $x$ be a point of a connection from $\gamma_1(\mathcal E_0)$ to
$\gamma_2(\mathcal E_0)$, where $\gamma_1,\gamma_2$ are two such families, equal or not,
and suppose that the connection is transverse in the level. Then $W^u(\mathcal C_1)$ and
$W^s(\mathcal C_2)$ are transverse at $x$ in\/ $\mathbb M_0$, and near $x$ their
intersection is a surface\/ $\fM_*$ which is the union of connections from
$\gamma_1(\mathcal E)$ to $\gamma_2(\mathcal E)$, one for every $\mathcal E$ close to
$\mathcal E_0$, depending analytically on $\mathcal E$. The maps which send a point of\/
$\fM_*$ to the point of $\mathcal C_1$ whose orbit it approaches in the past, and to the
point of $\mathcal C_2$ whose orbit it approaches in the future, are local
diffeomorphisms.
\end{lemma}

\begin{proof}
The tangent space of $W^u(\mathcal C_1)$ at $x$ is the sum of the tangent space of the
unstable manifold of $\gamma_1(\mathcal E_0)$, which lies in the tangent space of the
level, and of a line on which $dK_*\ne0$. The same holds for $W^s(\mathcal C_2)$. By
hypothesis the two subspaces of the level span its tangent space; hence the two tangent
spaces span the whole space, and their intersection has the dimension
$2(m'+1)-2m'=2$. The intersection of the two manifolds is invariant under the flow and
is cut by the levels along the transverse intersections, which are single orbits
depending analytically on the level. A point of\/ $\fM_*$ on the level $\mathcal E$ at the
time $t$ along its orbit has in the past the base point on $\gamma_1(\mathcal E)$ whose
phase is an analytic function of $\mathcal E$ plus $t/\mathcal T_1(\mathcal E)$; the map
$(\mathcal E,t)\mapsto(\text{phase},\mathcal E)$ has a nonzero Jacobian, and the action is
a coordinate equivalent to $\mathcal E$. The same holds in the future.
\end{proof}

\begin{proposition}[the passage near a family]\label{prop:models-passage}
Let the cycle $\gamma(\mathcal E_0)$ have a homoclinic orbit which is transverse in the
level, and let a twist chart of Proposition~\ref{prop:ring-family} for the family be
given, over an interval\/ $\mathsf I_j\ni\mathcal E_0$. There are a neighbourhood\/
$\mathsf I_\circ\subset\mathsf I_j$ of $\mathcal E_0$ and positive numbers $H$, $r_0$,
$c_A\le C_A$, and for every $\delta_r>0$ a number $\xi_2>0$, with the following property;
let $\varrho_c=\min(1,\frac12\delta_r)$. For every model chart with an error
$\xi\le\xi_2$, for every compact interval\/ $\mathsf C=[c_1,c_2]$ of classes such that
$\sigma\mathsf h$ maps the closure of\/
$\mathsf P_{\mathsf C}=(c_1-\varrho_c,c_2+\varrho_c)$ into\/ $\mathsf I_\circ$, and for
every ring of the twist chart for which the classes of\/ $\mathsf C$ are
$\frac12\delta_g$-inner, with \eqref{eq:ring-gap}, and whose edges have their centres at a
distance at least $\delta_r$ from\/ $\mathsf C$, there is a passage for\/ $\mathsf C$ in
the sense of Definition~\ref{def:ps-passage}, with this number $\varrho_c$, with $j=0$,
with the ball of radius $r_0$ in $\R^{m'-1}$ and with the numbers $H$, $c_A$, $C_A$. Its
section lies in a neighbourhood of a point of the homoclinic orbit, and the solutions of\/
\textup{(b1)} lie in a neighbourhood of the closure of this orbit.
\end{proposition}

\begin{proof}
\emph{The section.} Let $x^\times$ be a point of the homoclinic orbit at which the
velocity of one of the angles, say $x_1$, does not vanish. Let\/ $\mathcal S$ be the set
of the points of the extended phase space with $x_1=x_1(x^\times)$ which are close to
$x^\times$. On it the form $\vartheta-\mathcal K\,ds$ is
$J_\perp\cdot dx_\perp-\mathcal K\,ds$, and $s$, $x_\perp$, $J_\perp$, $\mathcal K$ are
coordinates, because $\partial\mathcal K/\partial J_1=\dot x_1\ne0$. By
Lemma~\ref{lem:models-transverse}, in the level $\mathcal E_0$ of the model the manifolds
$W^u(\gamma(\mathcal E_0))$ and $W^s(\gamma(\mathcal E_0))$ meet the section
$\{x_1=x_1(x^\times)\}$ of the level along two Lagrangian submanifolds of the space of
$(x_\perp,J_\perp)$ which are transverse at the image of $x^\times$. As in the proof of
Proposition~\ref{prop:edges-passage} we introduce linear coordinates $(z,R)$ with
$\sigma\,dJ_\perp\wedge dx_\perp=dR\wedge dz$ in which their tangent spaces are $\{R=z\}$
and $\{R=-z\}$, and put $Q=(s,z)$, $\lambda=(-\sigma\mathcal K,R)$. This is (a) of
Definition~\ref{def:ps-passage} with $j=0$.

\emph{The model.} For $\mathcal K=K_*$ the traces of $W^u(\mathcal C)$ and
$W^s(\mathcal C)$ on the section are, near the image of $x^\times$ and for the levels
close to $\mathcal E_0$, the sets
\[
 R=R^-(z,\mathcal E),\qquad R=R^+(z,\mathcal E),\qquad
 R^\mp(z,\mathcal E)=\pm z+O\bigl(|z|^2+|\mathcal E-\mathcal E_0|\bigr),
\]
with $-\sigma K_*=-\sigma\mathcal E$ as the component of $\lambda$ conjugate to $s$; the
derivatives of the remainders with respect to $z$ are
$O(|z|+|\mathcal E-\mathcal E_0|)$. By Proposition~\ref{prop:ring-family}, for the model
the fibres of the points of the cylinder are their strong unstable and strong stable
manifolds, and the coordinates on the cylinder are a phase $a$ and the action $p$, with
$\mathcal E=\sigma\mathsf h(p)$ and with the frequency\/ $\mathsf h'(p)$ of the phase.
Let $\phi_-(z,p)$ be the phase of the base of the point of the first trace with the
coordinates $z$ and with the level $\sigma\mathsf h(p)$, and $\phi_+(z,p)$ the same for
the second trace; these are analytic functions, defined up to an integer which we fix by
continuity. The label of the point read at the index $n$ is obtained from the base, which
is taken at the time $s$, by the flow on the cylinder during the time $nd-s$:
\begin{equation}\label{eq:models-traces}
 A^n_\pm(Q,p)=\phi_\pm(z,p)+(nd-s)\,\mathsf h'(p),\qquad
 \lambda^n_\pm(Q,p)=\bigl(-\mathsf h(p),\,R^\pm(z,\sigma\mathsf h(p))\bigr).
\end{equation}
Let $C_\phi$ be a bound for the derivatives of $\phi_\pm$ with respect to $p$, let
$\tau_{\max}$ be a bound for the time in which the points of the section near $x^\times$
are reached from the parts of the local fibres of the cylinder with the fibre coordinate
less than $r_f/(2C_f)$, and reach them, and let
$H=\max\bigl((C_\phi+2)/\mathsf t_-+1,\ \tau_{\max}+1\bigr)$, so that \eqref{eq:ps-H}
holds. For the admissible indices of the unstable side
$nd-s\le-H+\frac12$, so that
$\partial_pA^n_-\le-(H-\frac12)\mathsf t_-+C_\phi\le-2$, and
$\partial_pA^n_-\ge-(H+\frac12)\mathsf t_+-C_\phi$; symmetrically for the stable side.
This is (b3) with $c_A=1$ and $C_A=(H+\frac12)\mathsf t_++C_\phi$. For $|z|=r_0$ and for
the levels $\mathcal E_\pm=\sigma\mathsf h(p_\pm)$ of all the momenta
$p_\pm\in\mathsf P_{\mathsf C}$, which lie in\/ $\mathsf I_\circ$ by hypothesis,
\[
 z\cdot\bigl(R^-(z,\mathcal E_-)-R^+(z,\mathcal E_+)\bigr)
 \ge2r_0^2-C\,r_0^3-C\,r_0\,\bigl(|\mathcal E_--\mathcal E_0|+|\mathcal E_+-\mathcal E_0|\bigr),
\]
which is positive if $r_0$ is small and then\/ $\mathsf I_\circ$ is a small neighbourhood
of $\mathcal E_0$, on which the traces $R^\pm$ and the phases $\phi_\pm$ are defined. This
is (c); the numbers $r_0$, $H$, $c_A$, $C_A$ and the interval\/ $\mathsf I_\circ$ do not
depend on $\delta_r$.

\emph{The perturbation.} For a chart with a small error the fibres of the twist chart,
the flow during a bounded time, the section and its coordinates are close in $C^1$, at
fixed times and with respect to the space variables, to those of the model, by
Proposition~\ref{prop:ring-family}(b) and Proposition~\ref{prop:ring-normal}, and the labels are obtained
from the bases by the flow of the restricted system during a time at most $H+1$. Hence
the traces are parametrized by $(Q,p)$ with functions which differ from
\eqref{eq:models-traces} by terms small in $C^1$ with $\xi$, and (b1), (b3), (c) hold with
slightly worse constants; (b2) holds by the definition of the labels and the periodicity
in $s$. The closure of\/ $\mathsf P_{\mathsf C}$ lies in $(p_-,p_+)$, because the centres
$p_\pm$ of the edges of the ring are at a distance at least $\delta_r>\varrho_c$ from\/
$\mathsf C$. Finally (d) holds for small $\xi$ by Lemma~\ref{lem:ps-slope}, applied with
its parameter $T$ so large that the bound of that lemma for the Lipschitz constants of the
invariant graphs is at most $\min(\varrho_c,1/(4C_A))$; the number
$\varrho_c=\min(1,\frac12\delta_r)$ is fixed before $\xi$, and this is the only place where
the threshold $\xi_2$ depends on $\delta_r$.
\end{proof}

\subsection{The chain along a family}\label{ss:models-family}

\begin{proposition}[the chain along a family]\label{prop:models-family}
Let the family $\gamma(\mathcal E)$ be analytic on a neighbourhood of a compact interval
$[\mathcal E_1,\mathcal E_2]$, with a twist, and let every cycle
$\gamma(\mathcal E)$, $\mathcal E_1\le\mathcal E\le\mathcal E_2$, have a homoclinic orbit
which is transverse in the level. Let $\ell_\circ>0$. There is $\xi_3>0$ such that for
every model chart with an error $\xi\le\xi_3$ there is a finite collection of twist charts
of Proposition~\ref{prop:ring-family}, of rings of these charts, of intervals of inner
classes and of passages of Proposition~\ref{prop:models-passage} for them, with the
following properties.
\begin{enumerate}[label=\textup{(\alph*)},leftmargin=*]
\item The intervals of the levels $\sigma\mathsf h(\mathsf C_i)$ which correspond to the
intervals of classes\/ $\mathsf C_i$ of the collection cover
$[\mathcal E_1+\ell_\circ,\mathcal E_2-\ell_\circ]$.
\item If\/ $\Reg$ satisfies the periodic exclusions and all the passages of the collection
satisfy \ref{M1}--\ref{M4}, \ref{K1}, \ref{K2}, then any two anchors of interior classes of
rational plateaux in the intervals\/ $\mathsf C_i$ are joined by a chain in $\Reg$.
\end{enumerate}
The cycles of these anchors are called the \emph{anchors of the family}. Every interval of
levels of length $\ell_\circ$ in $[\mathcal E_1+\ell_\circ,\mathcal E_2-\ell_\circ]$
contains the level of a class whose anchor is an anchor of the family.
\end{proposition}

\begin{proof}
For every $\mathcal E_0\in[\mathcal E_1,\mathcal E_2]$ we take an interval\/ $\mathsf I_j$
of Proposition~\ref{prop:ring-family} which contains it and the neighbourhood\/
$\mathsf I_\circ(\mathcal E_0)$ of Proposition~\ref{prop:models-passage}. Finitely many of
these neighbourhoods cover the compact interval; let $4\ell_1\le\ell_\circ$ be a Lebesgue
number of the covering, decreased if necessary so that
$\mathcal E_2-\mathcal E_1\ge3\ell_1$. We choose equally spaced points
$\mathcal E_1=e_0<e_1<\dots<e_N=\mathcal E_2$ with
$\frac34\ell_1\le e_i-e_{i-1}\le\ell_1$; then every
interval $[e_{i-2},e_{i+1}]$ lies in one of the neighbourhoods, with its twist chart\/
$\mathfrak T_i$ and its passage data. In each twist chart the level is a coordinate
equivalent to the momentum, with a derivative whose absolute value lies between two
positive constants $c_-\le c_+$, which we take the same for all the charts. We apply
Theorem~\ref{thm:ring-kam} to these charts with
$\gamma_{\mathrm K}$ so small that every interval of levels of length $\frac1{32}\ell_1$
contains the level of a centre of the set\/ $\mathsf D_{\mathrm K}$, and with $\epsilon$
small; this fixes the threshold for $\xi$. In
the chart\/ $\mathfrak T_i$ let\/ $\fA_i$ be a ring whose edges have the levels of their
centres within $\frac18\ell_1$ of $e_{i-2}$ and of $e_{i+1}$, let $\delta_g$ correspond to
a difference of levels smaller than $\frac18\ell_1$, and let\/ $\mathsf C_i$ be the
interval of the classes whose levels lie in $[e_{i-2}+\frac12\ell_1,e_{i+1}-\frac12\ell_1]$.
The gap condition \eqref{eq:ring-gap} is a smallness condition on $\xi$. The centres of the
edges of\/ $\fA_i$ are at a distance at least $\delta_r=3\ell_1/(8c_+)$ from\/ $\mathsf C_i$,
and for $\varrho_c=\min(1,\frac12\delta_r)$ the levels of the momenta of\/
$\mathsf P_{\mathsf C_i}$ lie within $\frac3{16}\ell_1$ of those of\/ $\mathsf C_i$, hence in
$[e_{i-2},e_{i+1}]$, which is contained in the neighbourhood\/ $\mathsf I_\circ$ of the
chart\/ $\mathfrak T_i$. So the passage of Proposition~\ref{prop:models-passage} for\/
$\mathsf C_i$, with this number $\delta_r$, exists. This gives (a), and the
last assertion follows from Proposition~\ref{prop:tw-density} and
Proposition~\ref{prop:ring-classes}(b): the rotation number is not constant on an
interval of classes whose levels fill an interval of length $\frac12\ell_\circ$, for
small $\xi$.

(b) By Corollary~\ref{cor:ps-chain} the anchors of one interval\/ $\mathsf C_i$ are
joined by chains. It remains to find a common anchor of\/ $\mathsf C_i$ and\/
$\mathsf C_{i+1}$. The levels of both intervals contain
$[e_{i-1}+\frac12\ell_1,e_{i+1}-\frac12\ell_1]$, of length at least $\frac12\ell_1$ by the
choice of the points. Let\/ $\fA'\subset\fA_{i+1}$ be a ring of the
chart\/ $\mathfrak T_{i+1}$ whose edges have the levels of their centres in the first and
in the last eighth of this interval. Its suspension consists of solutions which stay
within $C\xi$ of the part of the cylinder over the interval; by
Proposition~\ref{prop:ring-family}(b) this set lies in the tube of\/ $\mathfrak T_i$, so
by \ref{T3r}, respectively by Proposition~\ref{prop:ring-restricted}(a), the ring\/
$\fA'$ lies in the chart\/ $\mathfrak T_i$. The times of the two charts coincide. The
coordinates $(a,p)$ of the two charts on the cylinder are two systems of a phase and an
action of the same family, so they are related by a map of the form
$(a,p)\mapsto(\pm a+\varphi(p),\pm p+\mathrm{const})$ with an analytic function
$\varphi$, and the map $\tau$ of Section~\ref{ss:common-clock} differs from it by $C\xi$
in $C^1$. Such a map sends the graphs of functions with a small slope to graphs; this
bounds the number $\epsilon$ of Theorem~\ref{thm:ring-kam}. Thus the hypotheses of
Lemma~\ref{lem:common-inside} hold. We choose a rational number strictly between the
rotation numbers of the edges of\/ $\fA'$ which is the rotation number of an inner class
of\/ $\fA'$ whose level lies in the middle half of the interval; by
Lemma~\ref{lem:common-inside}(a) and Proposition~\ref{prop:ring-classes}(b) the
corresponding number of the chart\/ $\mathfrak T_i$ is the rotation number of a class of\/
$\mathsf C_i$. By Lemma~\ref{lem:common-inside}(c) the two minimizing cycles coincide. The
minimizing cycle of a given type of the chart\/ $\mathfrak T_{i+1}$ does not depend on the
ring, so the common cycle is an anchor of a class of\/ $\mathsf C_{i+1}$ and of a class
of\/ $\mathsf C_i$, the plateaux having interior classes in these intervals as in the
proof of Proposition~\ref{prop:edges-neighbours}.
\end{proof}

\subsection{Arrows}\label{ss:models-arrow}
Let $\gamma_1(\mathcal E)$ and $\gamma_2(\mathcal E)$ be two families as above, with the
cylinders $\mathcal C_1$, $\mathcal C_2$, and suppose that for a level $\mathcal E_0$ there
is a connection from $\gamma_1(\mathcal E_0)$ to $\gamma_2(\mathcal E_0)$ which is
transverse in the level. Let\/ $\mathfrak T_1$, $\mathfrak T_2$ be twist charts of
Proposition~\ref{prop:ring-family} for the two families over intervals which contain
$\mathcal E_0$, with the steps $f_1$, $f_2$ and the coordinates $(a_1,p_1)$,
$(a_2,p_2)$.

For a model chart with a small error the unstable side of\/ $\mathfrak T_1$ and the
stable side of\/ $\mathfrak T_2$, transported by the flow of the chart along the
connection, meet the slice $s=0$ along two manifolds of dimension $m'+1$. By
Lemma~\ref{lem:models-transverse} and by the closeness of the fibres in $C^1$, near the
point of the connection they intersect transversally along a surface\/ $\fM$ of class
$C^1$, on which the labels $\pi_-$, read in the first chart at a fixed index $n_-<0$,
and $\pi_+$, read in the second chart at a fixed index $n_+>0$, are diffeomorphisms onto
open subsets of the two annuli. For the model the label $\pi_-$ of a point of the slice is
obtained from the point of\/ $\mathcal C_1$ whose orbit it approaches in the past, by the
flow on the cylinder during the time $n_-d$; the first map, restricted to the surface\/
$\fM_*$ of Lemma~\ref{lem:models-transverse}, is a local diffeomorphism, the \emph{base
map}, which does not depend on $d$, and the same holds for $\pi_+$. Since the indices are
fixed, $n_\pm d\to0$ as $d\to0$. We fix an open rectangle\/ $\mathcal D$ in the annulus of
the first chart, with compact closure in the image of the base map of the model, and put
\[
 S=\pi_+\circ\pi_-^{-1}:\mathcal D\to\T\times\mathsf P_2 ;
\]
let $S_*$ be the map defined in the same way by the two base maps of the model. Then $S$ is
defined and close to $S_*$ in $C^1$ if $d$ and the error of the chart are small, depending
on the model, the two families, the connection and the rectangle. By the remark at the end
of
Section~\ref{ss:ring-sides}, $S^*(dp_2\wedge da_2)=\sigma_1\sigma_2\,dp_1\wedge da_1$; in
particular $S$ preserves the area. Let\/ $\fA_1$ and\/ $\fA_2$ be rings of the two charts,
satisfying \eqref{eq:ring-gap}, such that the momenta of the points of\/
$\overline{\mathcal D}$, respectively of $S(\overline{\mathcal D})$, are $\delta_g$-inner
classes of\/ $\fA_1$, respectively of\/ $\fA_2$; such rings exist for small $\xi$ by
Theorem~\ref{thm:ring-kam}, if the rectangle is small enough with respect to the intervals
of the charts. The interior of a ring is invariant under the step and its inverse, and the
triple $(f_1,f_2,S)$, with the steps restricted to the interiors of the rings, that is,
with the domains\/ $\mathcal D_{f_i}=\mathcal D_{f_i}'=\Int\fA_i$, is in the situation of
two rings of Section~\ref{sec:words}. As for the passages, the conditions \ref{K1},
\ref{K2} are imposed in a local form, because the surface\/ $\fM$ has a symmetry: if
$w\in\fM$ and the solution
of the chart through $w$ passes at the time $jd$, $j\in\Z$, through a point whose
translate $w'$ by $-jd$ in the time lies in\/ $\fM$, then, since the labels are read at
fixed indices, $\pi_-(w')=f_1^j(\pi_-(w))$ and $\pi_+(w')=f_2^j(\pi_+(w))$. Thus
$S\circ f_1^j=f_2^j\circ S$ at the point $\pi_-(w)$, and for small $d$ and $j=1$ this holds
on an open subset of\/ $\mathcal D$, on which the closed word $S^{-1}f_2^{-1}Sf_1$ is the
identity. We say that the arrow \emph{satisfies \ref{K1}, \ref{K2}} if every point of\/
$\mathcal D$ has an open neighbourhood\/ $\mathcal D'\subset\mathcal D$ such that
\ref{K1}, \ref{K2} hold for the closed words of the two rings which are formed with the
steps $f_1$, $f_2$ on\/ $\Int\fA_1$, $\Int\fA_2$ and the restriction of $S$ to\/
$\mathcal D'$. These are conditions on the three maps. The collection of the two twist
charts, the rings, the indices, the rectangle and the map $S$ is called an \emph{arrow}
from the first family to the second one at the level $\mathcal E_0$
\textup{(}Figure~\ref{fig:arrow}\textup{)}.

\input{figures/fig-arrow}

\begin{proposition}[an arrow gives a link]\label{prop:models-arrow}
There are $\xi_4>0$ and $d_4>0$, depending on the model, on the two families, on the
connection and on the rectangle of the arrow, such that for every model chart with an
error $\xi\le\xi_4$ and a step $d\le d_4$ the following holds. Suppose that\/ $\Reg$ satisfies the periodic exclusions and that the
arrow satisfies \ref{K1}, \ref{K2} in the sense defined above. Then there are an anchor $\gamma_u$ of a $\frac12\delta_g$-inner class of\/ $\fA_1$,
an anchor $\gamma_v$ of a $\frac12\delta_g$-inner class of\/ $\fA_2$, and a link from
$\gamma_u$ to $\gamma_v$ in $\Reg$.
\end{proposition}

\begin{proof}
\emph{A point with two labels on invariant circles.} We apply Theorem~\ref{thm:ring-kam}
to both charts, on intervals of momenta which contain the projections of\/
$\overline{\mathcal D}$ and of its image under the map $S_*$ of the model, with
$\epsilon\le\frac18$ and with $\gamma_{\mathrm K}$ so small that in each chart the
complement of the union of the invariant circles has, inside the rectangle spanned by the
corresponding set, an area smaller than a third of the area of\/ $\mathcal D$; this is
possible by the remark after the theorem, and it fixes the threshold $\xi_4$, together
with the condition that $S$ is defined on\/ $\mathcal D$ and close to $S_*$, which also
fixes $d_4$. Let
$\mathcal D_1\subset\mathcal D$ be the set of the points which lie on circles
$\Gamma_1(p_\circ)$ of the first chart whose centres are points of density of the set of
the centres, and $\mathcal D_2\subset S(\mathcal D)$ the analogous set of the second
chart. The areas of\/ $\mathcal D\setminus\mathcal D_1$ and of
$S(\mathcal D)\setminus\mathcal D_2$ are smaller than a third of the area of\/
$\mathcal D$, and $S$ preserves the area. Hence there is $x\in\mathcal D_1$ with
$S(x)\in\mathcal D_2$. Let $\Gamma_1\ni x$ and $\Gamma_2\ni S(x)$ be the circles; each of
them is a limit of invariant circles of its chart from both sides, and on each of them
the step is conjugate to an irrational rotation, so it is its own minimal set.

\emph{A point which leaves the second circle.} Let\/ $\mathcal D'\ni x$ be an open subset
of\/ $\mathcal D$ for which \ref{K1}, \ref{K2} hold with the restriction of $S$. By
Proposition~\ref{prop:wd-two}, applied to $(f_1,\Gamma_1)$, $(f_2,\Gamma_2)$ and this
restriction, no open arc of $\Gamma_1\cap\mathcal D'$ is mapped by $S$ into $\Gamma_2$.
Hence there is $y\in\Gamma_1\cap\mathcal D'$, arbitrarily close to $x$, with
$S(y)\notin\Gamma_2$. Let $I$ be the interval of the angles between those of $x$ and
$y$, so short that the image under $S$ of the arc of $\Gamma_1$ over the closure of $I$
lies over the interior of a short interval $B$ of the angles of the second chart.

\emph{The four circles.} On the side of $\Gamma_2$ which contains $S(y)$ we choose an
invariant circle $\Lambda$ of the second chart, so close to $\Gamma_2$ that it separates
$S(y)$ from $\Gamma_2$. Then $S(x)$ and $S(y)$ lie strictly on different sides of
$\Lambda$. By continuity we can choose two invariant circles $\Gamma_1^\pm$ of the first
chart, on the two sides of $\Gamma_1$ and so close to it, that the closed curvilinear
quadrangle $\Pi_1$ between them over the closure of $I$ lies in\/ $\mathcal D$, its image
lies over the interior of $B$, and the images of its two sides which lie over the ends of
$I$ are on different sides of $\Lambda$, at a height at least $2\delta_\Lambda>0$ above,
respectively below, the circle $\Lambda$. Finally we choose two invariant circles
$\Lambda^\pm$ of the second chart on the two sides of $\Lambda$, within $\delta_\Lambda$
of it in height.

\emph{The anchors.} The rotation numbers of $\Gamma_1^-$ and $\Gamma_1^+$ are
different. We take a rational number strictly between them. By
Proposition~\ref{prop:ring-classes}(b) and by the continuity of the rotation number it is
the rotation number of a $\frac12\delta_g$-inner class of the ring\/ $\fA_1$ whose
momentum is close to those of the points of $\Gamma_1$, and we may take an interior class
of its plateau, as in the proof of Proposition~\ref{prop:edges-neighbours}; let $\gamma_u$
be its anchor. The thin ring between $\Gamma_1^-$ and $\Gamma_1^+$ is not required to have
inner classes: it serves only to localize the cycle. By
Proposition~\ref{prop:ring-classes}(c), $\gamma_u$ is a hyperbolic cycle in $\Reg$, and by
Lemma~\ref{lem:tw-between}(b) its periodic orbit and the unstable curves of the points of
this orbit lie between $\Gamma_1^-$ and $\Gamma_1^+$. In the same way we obtain an anchor
$\gamma_v$ of a class of\/ $\fA_2$ whose periodic orbit, with its stable curves, lies
between $\Lambda^-$ and $\Lambda^+$.

\emph{Long arcs.} By Proposition~\ref{prop:tw-plateau}(d) the neighbouring lifted points
of the periodic orbit of $\gamma_u$ are joined by connections in both directions, which
are orbits of the ring. By \ref{Pe3} and Proposition~\ref{prop:ring-cycles}(a) the
unstable and the stable curves of the periodic points are transverse inside the annulus
at these points: a common tangent line of the two curves would be a common line of the
tangent spaces of the unstable and of the stable manifold of the cycle which is not the
line of the flow. By Proposition~\ref{prop:ch-arcs} the unstable curve of a point of the
orbit contains arcs of an arbitrarily large angular extent, lying between $\Gamma_1^\pm$.
Such an arc, of extent greater than one plus the length of $I$, contains a subarc
$\beta_u$ which lies over the closure of $I$, joins the two sides of $\Pi_1$ over the
ends of $I$ and has no other points over these ends: we take the part of the arc between
its last point over one end and the first later point over the other end. In the same way
the stable curve of the periodic orbit of $\gamma_v$ contains an arc $\beta_v$ between
$\Lambda^\pm$ which lies over the closure of $B$ and joins the two sides of the
corresponding quadrangle over the ends of $B$ \textup{(}Figure~\ref{fig:arrow-link}\textup{)}.

\input{figures/fig-arrow-link}

\emph{The intersection.} Let $s\mapsto\beta_u(s)$ and $t\mapsto\beta_v(t)$,
$0\le s,t\le1$, be parametrizations, let $\mathsf u$ be the angle of the second chart, on
the lift over $B$, and\/ $\mathsf v$ the height above $\Lambda$. Consider the map of the
unit square to the plane
\[
 (s,t)\mapsto\Bigl(\mathsf v\bigl(S(\beta_u(s))\bigr)-\mathsf v\bigl(\beta_v(t)\bigr),\
 \mathsf u\bigl(S(\beta_u(s))\bigr)-\mathsf u\bigl(\beta_v(t)\bigr)\Bigr).
\]
For $s=0$ and $s=1$ the point $S(\beta_u(s))$ lies on the images of the two sides of
$\Pi_1$, at heights at least $2\delta_\Lambda$ of opposite signs, while
$|\mathsf v(\beta_v(t))|\le\delta_\Lambda$; so the first component has opposite signs on
these two sides of the square. For
$t=0$ and $t=1$ the point $\beta_v(t)$ lies over the two ends of $B$, while
$S(\beta_u(s))$ lies over the interior of $B$; so the second component has opposite signs
on the other two sides. Hence the restriction of the map to the boundary of the square is
homotopic, in the plane without the origin, to the restriction of a linear isomorphism
onto a rectangle centred at the origin, and has the degree $\pm1$. Therefore the map
vanishes at an interior point: there are $s,t$ with $S(\beta_u(s))=\beta_v(t)$.

\emph{The link.} The point of\/ $\fM$ whose labels are $\beta_u(s)$ and $\beta_v(t)$ lies
on a solution of the chart which approaches in the past the solution of the label
$\beta_u(s)$, a point of the unstable curve of the periodic orbit of $\gamma_u$, and in
the future the solution of $\beta_v(t)$, a point of the stable curve of that of
$\gamma_v$. Hence its image is a point of
$W^u_{\Reg}(\gamma_u)\cap W^s_{\Reg}(\gamma_v)$: the solution stays in a neighbourhood of
the two cylinders and of the connection, which is mapped into $\Reg$. By \ref{Pe3} it is
a link.
\end{proof}

The anchors $\gamma_u$, $\gamma_v$ are minimizing cycles of the two twist charts for
classes whose levels lie in the projections of\/ $\mathcal D$ and of $S(\mathcal D)$, up
to $\delta_g$. The minimizing cycle of a given type of a twist chart does not depend on the
ring; but the anchors of a family were defined in Proposition~\ref{prop:models-family} by
means of a fixed collection of twist charts, and two twist charts of one family need not
have the same minimizing cycles. Therefore, when an arrow is used together with that
proposition, the charts\/ $\mathfrak T_1$, $\mathfrak T_2$ are taken from the collections
of the two families, and the rectangle is so small that the levels of the points of\/
$\mathcal D$ and of $S(\mathcal D)$ lie, with the margin $\delta_g$, in the intervals of
levels $\sigma\mathsf h(\mathsf C_i)$ of these charts. Then $\gamma_u$ and $\gamma_v$ are
anchors of the two families. Note that the arrow is directed, and that the thin rings and the
length of the arcs are chosen for the given system, without any uniformity.

\subsection{Strips}\label{ss:nodes-strip}
The third structure is an invariant cylinder of the model on which the dynamics is close
to a free rotation with a twist, whose frequency may vanish. Let the model have the form
\begin{equation}\label{eq:models-strip}
 K_*=\mathsf h_0(J)+N(\zeta)+G_*(Y,J,\zeta)
\end{equation}
in coordinates $(Y,J,\zeta)$, that is, after the composition with a local diffeomorphism\/
$\varpi:\T\times\mathsf P_0\times\mathbb S\to\mathbb M_0$ which is injective on the set\/
$|\zeta|<3\rho_1$ and satisfies\/ $\varpi^*\vartheta=J\,dY+P\cdot dx$ up to a closed and an
exact form; here $\zeta=(x,P)$ ranges in an open set\/ $\mathbb S$ of\/
$\R^{2(m'-1)}$, the function\/ $\mathsf h_0$ has a second derivative of constant sign
with\/ $\mathsf t_-\le|\mathsf h_0''|\le\mathsf t_+$, the function $N$ has a hyperbolic
equilibrium at $\zeta=0$ with a loop satisfying \textup{(i)}--\textup{(iii)} of
Proposition~\ref{prop:edges-passage}, and $G_*$ is small. The closed and the exact form
are included in the forms $\beta_\Xi$ and $dR_\Xi$ of the chart, so that the model chart
is a reduced chart with the form $J\,dY+P\cdot dx$ near the set $\zeta=0$, which is
identified with its image. The first derivative of\/
$\mathsf h_0$ is not restricted; in particular it may vanish inside\/ $\mathsf P_0$.

\begin{proposition}[the strip]\label{prop:models-strip}
Let\/ $\mathsf h_0$, $N$ with its loop, and intervals\/
$\mathsf P_1\Subset\mathsf P_0$ be given, where the length of\/ $\mathsf P_0$ is
arbitrary, and let\/ $\mathsf C\subset\sigma\mathsf P_1$ be a compact interval whose
distance to the complement of\/ $\sigma\mathsf P_1$ is $5\varrho_\circ>0$. There is
$\xi_5>0$, depending only on the bounds for the derivatives of\/ $\mathsf h_0$ of orders
two to $k$, on $N$ with its loop, on $\varrho_\circ$ and on the distance from\/
$\mathsf P_1$ to the complement of\/ $\mathsf P_0$, but not on the lengths of the
intervals, such that if the norm of $G_*$
in $C^k$ and the error $\xi$ of the model chart are at most $\xi_5$, then:
\begin{enumerate}[label=\textup{(\alph*)},leftmargin=*]
\item there is a twist chart over\/ $\mathsf P_1$ as in
Proposition~\ref{prop:ring-normal}, with
\[
 \mathsf h(p)=\sigma\,\mathsf h_0(\sigma p),\qquad
 \sup_s\|g(s,\cdot)\|_{C^{k-5}}\le C\,\bigl(\|G_*\|_{C^k}+\xi\bigr);
\]
\item it has a ring for which the classes of\/ $\mathsf C$ are $\frac12\delta_g$-inner,
with \eqref{eq:ring-gap} for $\delta_g=\varrho_\circ$, and a passage for\/ $\mathsf C$ as
in Proposition~\ref{prop:edges-passage};
\item if\/ $\Reg$ satisfies the periodic exclusions and the passage satisfies
\ref{M1}--\ref{M4}, \ref{K1}, \ref{K2}, then any two anchors of interior classes of
rational plateaux in\/ $\mathsf C$ are joined by a chain in $\Reg$.
\end{enumerate}
If the bounds for the derivatives of\/ $\mathsf h_0$, the function $N$ in $C^k$ and the
hyperbolic operator of its equilibrium depend continuously on a parameter which ranges in a
compact set, and the loop is chosen continuously, then $\xi_5$ and the radius of the tube of
the twist chart in \textup{(a)} can be taken independent of the parameter.
\end{proposition}

\begin{proof}
(a) is Proposition~\ref{prop:ring-normal}: the Hamiltonian of the chart is
$\mathsf h_0+N+G$ with $G=G_*+(\mathcal K-K_*)$. Its constants depend on\/
$\mathsf h_0$ only through the bounds for the derivatives of orders at least two, and the
length of the interval of $J$ does not enter, because Theorem~\ref{thm:hyp} is uniform
with respect to the kept variables. (b) Let\/ $\mathsf C=[c_1,c_2]$.
Lemma~\ref{lem:ring-gf} is applied with the intervals\/ $\mathsf P'$, $\mathsf P''$ of the
points of\/ $\sigma\mathsf P_1$ at a distance greater than $\frac14\varrho_\circ$,
respectively $\frac12\varrho_\circ$, from its ends; its constants depend on the distances
between the ends only. Theorem~\ref{thm:ring-kam} is applied twice, with
$p_1=p_2=c_1-2\varrho_\circ$ and with $p_1=p_2=c_2+2\varrho_\circ$, with
$\varrho=\varrho_\circ$, $\gamma_{\mathrm K}=\frac12$ and
$\epsilon\le\frac14\varrho_\circ$; it gives circles with centres
$p_-\in[c_1-3\varrho_\circ,c_1-\varrho_\circ]$ and
$p_+\in[c_2+\varrho_\circ,c_2+3\varrho_\circ]$, and the ring between them lies in\/
$\T\times\mathsf P''$. The classes of\/ $\mathsf C$ are $\varrho_\circ$-inner classes of
this ring. Neither the theorem, applied near the two ends, nor the gap condition
\eqref{eq:ring-gap} involves the length of the ring. The passage is that of
Proposition~\ref{prop:edges-passage}, with $G$ in place of the function denoted there by
the same letter and with $\delta_r=\varrho_\circ$, since the centres of the edges are at a
distance at least $\varrho_\circ$ from\/ $\mathsf C$; its thresholds do not depend on the
lengths of the intervals either. (c) is Corollary~\ref{cor:ps-chain}. The last assertion
follows from the uniformity of the numbers of Proposition~\ref{prop:ring-normal} for a
small deviation of the linear part \textup{(}Theorem~\ref{thm:hyp}\textup{)}, by a finite
covering of the compact set of the parameters, and from the last assertion of
Proposition~\ref{prop:edges-passage}.
\end{proof}

The proposition contains the passage of the weak frequency through zero: if\/
$\mathsf h_0'$ vanishes at a point of\/ $\mathsf C$, the rotation numbers of the classes
of\/ $\mathsf C$ fill an interval around zero, and the anchors on the two sides of the
zero are joined by a chain. No division by the frequency occurs in the argument.

To identify cycles which are known to lie near the cylinder with cycles on the graph of
the strip, the tube of the twist chart, whose radius is determined by the proof of
Theorem~\ref{thm:hyp}, may be too thin. The next lemma enlarges it.

\begin{lemma}[a larger tube]\label{lem:models-tube}
In the situation of Proposition~\ref{prop:ring-normal} let\/ $\mathbb B$ be a compact
neighbourhood of the origin in the space of $\zeta$ such that\/ $\mathbb V$ contains\/
$\T\times\mathsf P_0\times\mathbb B$ and on this set\/
$\mathcal K=\mathsf h_0(J)+N(\zeta)+G$ with a function $N$ of class $C^2$ which does not
depend on $s$, $Y$, $J$. Suppose that there are a function $\Phi$ of class $C^1$ on\/
$\mathbb B$ with $\Phi(0)=0$ and a constant $c_\Phi>0$ such that the derivative of $\Phi$
along the Hamiltonian vector field of $N$ is at least $c_\Phi\,|\zeta|^2$ on\/
$\mathbb B$. If the norm of $G$ in $C^1$ on\/ $\T\times\mathsf P_0\times\mathbb B$ is small
enough, depending on\/ $\mathbb B$, $N$, $\Phi$, $c_\Phi$ and on the radius $\rho$ of the
tube, then every solution of the system of the chart which is defined for all $s\in\R$
and satisfies $J(s)\in\mathsf P_1^\flat$, $\zeta(s)\in\mathbb B$ for all $s$, satisfies\/
$|\zeta(s)|<\rho$ for all $s$, and therefore lies on the graph.
\end{lemma}

\begin{proof}
Let $C_\Phi$ be a bound for\/ $|\nabla\Phi|$ on\/ $\mathbb B$ such that also\/
$|\Phi(\zeta)|\le C_\Phi|\zeta|$ on\/ $\mathbb B$, let $V_\circ$ be a bound for the field of
$N$ on\/ $\mathbb B$ plus one, and let $\epsilon\le1$ be the bound for the derivatives of
$G$. Along a solution with $\zeta(s)\in\mathbb B$ the velocity of $\zeta$ is at most
$V_\circ$, and the derivative of $\Phi$ is at least $c_\Phi|\zeta|^2-C_\Phi\epsilon$.
Suppose that\/ $|\zeta(s_0)|\ge\rho$ for some $s_0$. Then\/ $|\zeta(s)|\ge\frac12\rho$ for\/
$|s-s_0|\le\rho/(2V_\circ)$, and on this interval, of length $\rho/V_\circ$, the function
$\Phi$ increases at least by
\[
 A_0=\frac{\rho}{V_\circ}\Bigl(\tfrac14c_\Phi\rho^2-C_\Phi\epsilon\Bigr)
 \ge\frac{c_\Phi\rho^3}{8V_\circ}\qquad\text{if }C_\Phi\epsilon\le\tfrac18c_\Phi\rho^2 .
\]
Let $\rho'\in(0,\frac12\rho)$ be so small that $2C_\Phi\rho'<c_\Phi\rho^3/(8V_\circ)$, and
let $C_\Phi\epsilon\le\frac12c_\Phi\rho'^2$. While\/ $|\zeta|\ge\rho'$ the derivative of
$\Phi$ is at least $\frac12c_\Phi\rho'^2>0$. Since $\Phi$ is bounded on\/ $\mathbb B$, the
solution cannot stay outside the ball of radius $\rho'$ on a half-line; so there are a
last time $s_-<s_0$ and a first time $s_+>s_0$ with\/ $|\zeta(s_\pm)|\le\rho'$. On
$[s_-,s_+]$ we have\/ $|\zeta|\ge\rho'$, so $\Phi$ does not decrease there, and this
interval contains the interval\/ $|s-s_0|\le\rho/(2V_\circ)$. Hence
$\Phi(\zeta(s_+))-\Phi(\zeta(s_-))\ge A_0$, while\/
$|\Phi(\zeta(s_\pm))|\le C_\Phi\rho'$; this contradicts the choice of $\rho'$. Thus\/
$|\zeta(s)|<\rho$ for all $s$, the solution stays in the tube, and \ref{T3r} applies.
\end{proof}

For a system of pendulums $N=\sum_j\mathsf s_j\bigl(\frac12P_j^2+\cos(2\pi x_j)-1\bigr)$
with signs\/ $\mathsf s_j$, written near its saddle $x=0$, $P=0$, the function
$\Phi=\sum_j\mathsf s_jx_jP_j$ has the derivative
$\sum_j\bigl(P_j^2+2\pi x_j\sin(2\pi x_j)\bigr)$, which is at least\/
$|P|^2+8|x|^2$ for\/ $|x_j|\le\frac14$; the same holds, with smaller constants, for a
system whose kinetic matrix and potential are close to these. Thus the lemma applies with
the set\/ $\mathbb B=\{|x_j|\le\frac14,\ |P|\le1\}$, which is much larger than the tube.

\section{The nodes of a route}\label{sec:dyn-nodes}

We now pass through the nodes. At a node the route leaves the domain of the edge charts of
one of its two sides: the edge chart of the junior row is not valid near the node, because
the senior harmonic is resonant there and is not small. Its place is taken by the model of
the node. On the side of the junior row the invariant cylinder of the edge is continued by
a family of cycles of the model, from the cut to the neighbourhood of the old saddle; there
the model has connections with the cycles of the cylinder of the old saddle, the strip; and
the strip either joins the two halves of the route at an old-wall node, or is continued by
the edge of the senior row at a free turn. We apply the results of
Section~\ref{sec:dyn-models} to these structures and join them with the stations of the
edges. The section ends with the proofs of Theorem~\ref{thm:nodes-chains} and of
Theorem~\ref{thm:dyn-main}.

The level $(F,E)$, the route $\mathfrak r=\mathfrak r^\varrho$ and its regular domain
$\Reg$ are fixed. The choices of Part~V are made with the additional conditions
\ref{O1}--\ref{O5}; each time a threshold is used we say which condition provides it.

\subsection{The charts of the nodes}\label{ss:nodes-charts}
There are three kinds of nodes.

\emph{Nodes for $n=3$.} Let $a$ be a node. By Proposition~\ref{prop:three-node} and
Remark~\ref{rem:node-comments}(3), the node chart, in the time multiplied by $1/\nu_a$,
is a model chart in the sense of Section~\ref{sec:dyn-models}, with $m'=m=2$, with the
step $\delta/\nu_a$, with the model $\sigma_a\mathsf H_a$ on the covering $\R^2/\Lambda_a$
of index $N_a$, on a set\/ $|J|\le\rho_a$, and with an error at most
$C(\sqrt\lambda+|E-E_*|+\|w-w_*\|)$, where $C$ depends on $\rho_a$. The function\/
$\mathsf H_a$ is the model of two active angles \eqref{eq:three-model}, with its strength
$\eta_a$, its cut $e_a$ and its correction\/ $\Psi_a$, and the conclusions of
Theorem~\ref{thm:active} and of Propositions~\ref{prop:lift}, \ref{prop:ends} hold for it.
The \emph{width} $\rho_a$ of the node chart is so large that the set\/ $|J|\le\rho_a$
contains the cycles of the model which are used below, up to those of the levels near the
cut, with the neighbourhoods in which the constructions below take place; so it is chosen
after the step \ref{VI3}, and it enters only the threshold $\lambda_0$ of the last step,
because Proposition~\ref{prop:three-node}(d) holds for every width. It is neither the
width $\rho_{\mathrm e}$ of the edge charts nor the auxiliary width of
Theorem~\ref{thm:prep-three}.

\emph{Old-wall nodes for $n\ge4$.} Let $i$ be an old-wall node. By
Proposition~\ref{prop:higher-walls} the node chart is a model chart with $m'=m$, the step
$\delta$, the model $\sigma_i\mathsf H_i$, where\/ $\mathsf H_i$ is the model
\eqref{eq:wall-H} with the data \eqref{eq:higher-wall-model}, and with an error at most
$C(\sqrt\lambda+|E-E_*|+\|w-w_*\|)$ on a set\/ $|J|\le\rho_i$; the conclusions of
Theorem~\ref{thm:wall} hold for\/ $\mathsf H_i$. The width $\rho_i$ is chosen in the same
way after the step \ref{X4}, Proposition~\ref{prop:higher-walls}(d) holding for every
width; it must contain the cycles of the cut, on which\/ $|I|$ is of the order of\/
$\sqrt{e_i}$, so it cannot be fixed before the cut.

\emph{Free turns for $n\ge4$.} Let $a$ be a free turn. By
Propositions~\ref{prop:turn-graph} and~\ref{prop:higher-turns} the common pairs are
eliminated, and in the variables \eqref{eq:turn-second} the system on the graph is a
restricted chart with $m'=2$, the step $\Delta=\varkappa_ad$, and, on a set\/
$|j|\le\rho$, the model $\sigma_a\mathsf H_a$ on a covering of index $N_a$, with an error
bounded by the right-hand side of \eqref{eq:turn-bounded}. The width $\rho$ is chosen
after the correction $\Psi_a$ in the same way; by \eqref{eq:turn-bounded} it enters only
the terms of the error which are made small in the last step. The conclusions of
Theorem~\ref{thm:active} and of Propositions~\ref{prop:lift}, \ref{prop:ends} hold
for\/ $\mathsf H_a$.

In all three cases we denote the model by\/ $\mathsf H$, the sign by $\sigma_{\mathsf H}$,
and the error of the model chart by $\xi_{\mathsf H}$. The condition \ref{O3} is:
$\xi_{\mathsf H}$ does not exceed the smallest of the thresholds $\xi_2,\dots,\xi_5$ of
Section~\ref{sec:dyn-models} for the finitely many families, connections and strips of the
model which are used below, and the thresholds of the junctions of this section. These
thresholds depend on the corrected model\/ $\mathsf H$, which is fixed in the steps
\ref{I3}--\ref{VI3}, respectively \ref{I4}--\ref{X4}; the error $\xi_{\mathsf H}$ is made
small by the last step of the preparation and, at a free turn with $n\ge4$, by the choice
of $\varkappa_a$, $\alpha_a$, $\xi$ before it, as described in
Remark~\ref{rem:turn-order}. The bounds $d_4$ of the arrows for the steps of the model
charts are conditions on the last step as well.

The models are symmetric with respect to the reversal of the time in the following sense:
Theorems~\ref{thm:active} and~\ref{thm:wall} give connections in both directions between
the same cycles. Therefore all the statements below hold for both signs
$\sigma_{\mathsf H}$; for $\sigma_{\mathsf H}=-1$ the families are the same sets,
described in the opposite direction, and the two connections of each pair exchange their
roles. We write the statements for the model\/ $\mathsf H$ itself.

\subsection{The descent from the cut to the old saddle}\label{ss:nodes-descent}
Let $\varepsilon=\pm1$ be one of the two signs of Theorem~\ref{thm:active}, respectively
of Theorem~\ref{thm:wall}, where it is denoted by $\sigma$. The model has:
\begin{itemize}[leftmargin=*]
\item in the first case \textup{(}$D>0$, respectively $s_1=1$\textup{)}, the family
$\gamma^\varepsilon(\mathcal E)$, $\mathcal E_P\le\mathcal E\le\mathcal E_{\mathrm{cut}}$;
\item in the second case \textup{(}$D<0$, respectively all the signs are $-1$\textup{)},
the families $\gamma^\varepsilon_{\mathrm{out}}(\mathcal E)$,
$\mathcal E_t\le\mathcal E\le\mathcal E_{\mathrm{cut}}$, and
$\gamma^\varepsilon_{\mathrm{in}}(\mathcal E)$, $\mathcal E_t\le\mathcal E\le\mathcal E_P$,
with a connection from the inner to the outer one at a level $\mathcal E'$ and a
connection from the outer to the inner one at a level $\mathcal E''$;
\item the cycle $P^\varepsilon$ of the level $\mathcal E_P$, the cycle $C_s^\varepsilon$ of
the same level, which belongs to an analytic family of cycles with a twist, the
\emph{saddle family}, and connections from $P^\varepsilon$ to $C_s^\varepsilon$ and from
$C_s^\varepsilon$ to $P^\varepsilon$.
\end{itemize}
All the cycles are hyperbolic in their levels and have no negative real multipliers
\textup{(}their multipliers are positive for the model of two active angles,
Theorem~\ref{thm:active}, and no multiplier is a negative real number for the wall model,
Theorem~\ref{thm:wall}(i), (iii)\textup{)}, the families have a twist, every cycle of
the first two items has a transverse homoclinic orbit, and the connections are transverse
in the levels. These properties are open, so the families extend to slightly larger
intervals of levels with the same properties, except near the level $\mathcal E_t$ of the
turning point in the second case, which is not approached: the levels
$\mathcal E',\mathcal E''$ lie strictly inside $(\mathcal E_t,\mathcal E_P)$. On the
coverings the same holds for the lifted cycles, by Proposition~\ref{prop:lift}. We fix a
twist chart\/ $\mathfrak T_C$ of Proposition~\ref{prop:ring-family} for the saddle family,
over an interval of levels which contains $\mathcal E_P$.

\begin{proposition}[the descent]\label{prop:nodes-descent}
Let $\ell_\circ>0$ be small; in Proposition~\ref{prop:nodes-cut} it is taken smaller than a
number which is determined by the corrected model and by the edge charts at the cut. There
is a finite collection of passages
of Proposition~\ref{prop:models-passage} for the families of the first two items, with
intervals of classes whose levels cover the intervals
$[\mathcal E_P-\ell_\circ,\mathcal E_{\mathrm{cut}}+\ell_\circ]$ in the first case and
$[\min(\mathcal E',\mathcal E'')-\ell_\circ,\mathcal E_{\mathrm{cut}}+\ell_\circ]$,
$[\min(\mathcal E',\mathcal E'')-\ell_\circ,\mathcal E_P+\ell_\circ]$ in the second, and of
arrows of Proposition~\ref{prop:models-arrow} for the connections of the model, one for
each connection, where for the two connections at the level $\mathcal E_P$ the levels of
the ring of the arrow in the chart\/ $\mathfrak T_C$ lie within the number $\nu_P$ of
Proposition~\ref{prop:nodes-saddle} from $\mathcal E_P$, with the following property.
Suppose that the error of the model chart is below the thresholds, that\/ $\Reg$ satisfies
the periodic exclusions, that the passages satisfy \ref{M1}--\ref{M4}, \ref{K1}, \ref{K2},
and that the arrows satisfy \ref{K1}, \ref{K2}. Then:
\begin{enumerate}[label=\textup{(\alph*)},leftmargin=*]
\item any two anchors of these families are joined by a chain in $\Reg$, in both
directions;
\item there are an anchor $\gamma_P$ of the family which contains $P^\varepsilon$ and an
anchor $\gamma_C$ of a $\frac12\delta_g$-inner class of the ring in\/ $\mathfrak T_C$ of
the arrow from $P^\varepsilon$ to $C_s^\varepsilon$, such that there is a link from
$\gamma_P$ to $\gamma_C$; and there are anchors $\gamma_P'$, $\gamma_C'$ of the same kind,
$\gamma_C'$ for the arrow from $C_s^\varepsilon$ to $P^\varepsilon$, with a link from
$\gamma_C'$ to $\gamma_P'$.
\end{enumerate}
\end{proposition}

\begin{proof}
We apply Proposition~\ref{prop:models-family} to each family, on the indicated intervals,
and Proposition~\ref{prop:models-arrow} to each connection, with rectangles so small that
the levels of their points lie in the intervals covered by the collections. In the first
case (a) is Proposition~\ref{prop:models-family}(b). In the second case the arrows at the
levels $\mathcal E'$ and $\mathcal E''$ give a link from an anchor of the inner family to
an anchor of the outer one and a link in the opposite direction; together with the chains
inside each family this gives chains between any two anchors of the two families, in both
directions. (b) is given by the two arrows at the level $\mathcal E_P$: the first chart of
the arrow is a twist chart of the collection of the family which contains $P^\varepsilon$
and the second is the chart\/ $\mathfrak T_C$, or conversely. The labels of the points of
the connection in\/ $\mathfrak T_C$ have the level $\mathcal E_P$; so, if the rectangle of
such an arrow is small, the ring of the arrow in\/ $\mathfrak T_C$ can be taken with
levels within $\nu_P$ of $\mathcal E_P$, its edges being circles of
Theorem~\ref{thm:ring-kam} near the levels $\mathcal E_P\pm\frac12\nu_P$ and $\delta_g$
corresponding to a difference of levels smaller than $\frac18\nu_P$; all this is fixed
before the threshold of Proposition~\ref{prop:models-arrow}. All the charts of the arrows
which belong to the families of the first two items are taken from the collections of
Proposition~\ref{prop:models-family}; hence the anchors given by the arrows, in particular
$\gamma_P$ and $\gamma_P'$, are anchors of these families, by the remark after
Proposition~\ref{prop:models-arrow}.
\end{proof}

\subsection{The junction at the cut}\label{ss:nodes-cuts}
The cycle of the level $\mathcal E_{\mathrm{cut}}$ of the family
$\gamma^\varepsilon$, respectively $\gamma^\varepsilon_{\mathrm{out}}$, is described by
the estimates \eqref{eq:active-far-end}, respectively \eqref{eq:wall-far-end}: the junior
pairs are close to their saddle, and the senior angle rotates. Let $p_b^\varepsilon$ be the
point of the edge of the junior row with the weak action
\[
 u_b=d\,N_a\,I_{a,\varepsilon}\quad(n=3),\qquad u_b=\delta\,I_{i,\varepsilon}\quad
 (\text{old-wall nodes},\ n\ge4),
\]
as in Propositions~\ref{prop:three-cuts} and~\ref{prop:higher-cuts}; the two signs give
points on the two sides of the node. The edge chart of the station at $p_b^\varepsilon$
contains the shift of the momenta of Lemma~\ref{lem:frozen}, which removes the harmonics
that are resonant at the node and not along the edge; their divisors are of the order
of\/ $|u_b|$, so this shift is not small with $d$. By Proposition~\ref{prop:edge-field}
and Corollary~\ref{cor:edge-node} \textup{(}see \eqref{eq:three-cut-shift}
and~\eqref{eq:higher-cut-shift}\textup{)} it is bounded in $C^1$ by
$C_{\mathrm S}\,\bigl(d+1/(N_a|I_{a,\varepsilon}|)\bigr)$ for $n=3$, and by
$C_{\mathrm S}\,\bigl(d/\vartheta+1/(\sqrt\vartheta\,|I_{i,\varepsilon}|)\bigr)$ at the
old-wall nodes with $n\ge4$, where the constant $C_{\mathrm S}$ is determined by the steps
\ref{I3}--\ref{IV3}, respectively \ref{I4}--\ref{V4}, by the width $\rho_{\mathrm e}$ and
by the lower bound for the twist in \eqref{eq:edge-twist} at the node. The condition
\ref{O4} is: the inequality \eqref{eq:three-cut-far}, respectively
\eqref{eq:higher-cut-far}, holds, so that $p_b^\varepsilon$ is an ordinary point, and the
cut is so far that
\begin{equation}\label{eq:nodes-cut}
 \frac{c_1\,(N_a+2)}{\sqrt{e_{\mathrm{cut}}}}+\frac{C_{\mathrm S}}{N_a\,|I_{a,\varepsilon}|}
 \le\frac14\,\min(1,\rho_{\mathrm{t}})\qquad(\varepsilon=\pm1),
\end{equation}
where $c_1$ is the constant of the model theorem and $\rho_{\mathrm t}$ is the radius of the
tubes of the twist charts of the edge of the junior row, given by
Proposition~\ref{prop:edges-chart}(a); for $n=3$ it is the number $\rho_{\mathrm t}(l_a)$.
For the old-wall nodes with $n\ge4$ the left-hand side is replaced by
$3c_1/\sqrt{\vartheta\,e_{\mathrm{cut}}}+C_{\mathrm S}/(\sqrt\vartheta\,|I_{i,\varepsilon}|)$.
The numbers $N_a|I_{a,\varepsilon}|$ and $|I_{i,\varepsilon}|$ are constant multiples of
$\sqrt{e_{\mathrm{cut}}}$, and the constants are known before the cut; so this is a lower
bound for the cut of the kind allowed in the steps \ref{V3} and \ref{IX4}.

\begin{proposition}[the cut]\label{prop:nodes-cut}
Let $n=3$, or let the node be an old-wall node. There is a number
$\nu_{\mathrm{cut}}>0$, which depends only on the corrected model, on $\rho_{\mathrm t}$
and on $C_{\mathrm S}$, with the following property. Let the number $\ell_\circ$ of
Proposition~\ref{prop:nodes-descent} be at most $\frac12\nu_{\mathrm{cut}}$. Under the
conditions \ref{O3}, \ref{O4}, if\/ $\Reg$ satisfies the periodic exclusions, then every
anchor of the family $\gamma^\varepsilon$, respectively $\gamma^\varepsilon_{\mathrm{out}}$,
whose level lies within $\ell_\circ$ of $\mathcal E_{\mathrm{cut}}$ is an anchor of the
station at $p_b^\varepsilon$, taken with the clock of the node chart, and such anchors
exist.
\end{proposition}

\begin{proof}
Let $\gamma$ be such an anchor. By the definition of the anchors of a family
\textup{(}Proposition~\ref{prop:models-family}\textup{)}, it is the anchor of an interior
class $c$ of a rational plateau in one of the intervals\/ $\mathsf C_i$ of the collection
which Proposition~\ref{prop:nodes-descent} uses. Let\/ $\mathfrak T_2$ and\/ $\fA_2$ be the
twist chart and the ring of this collection which belong to\/ $\mathsf C_i$, and let\/
$\mathfrak T_1=\mathfrak T(p_b^\varepsilon)$ be the twist chart of the station. By the
construction of the collection the levels of the points of\/ $\fA_2$ lie within
$\ell_\circ$ of the level of $c$, hence within $2\ell_\circ\le\nu_{\mathrm{cut}}$ of
$\mathcal E_{\mathrm{cut}}$, and\/ $\fA_2$ satisfies \eqref{eq:ring-gap} with a number
$\delta_g$ which is fixed before the threshold of Proposition~\ref{prop:models-family}. The
times of the two charts are proportional to the angle of the clock of the node chart,
which is adapted to the plane of the edge after a reordering of its rows. We verify the
hypotheses of Lemma~\ref{lem:common-inside} for the ring\/ $\fA_2$.

By Proposition~\ref{prop:three-cuts}, respectively~\ref{prop:higher-cuts}, and by the
estimates of the far end, quoted after Proposition~\ref{prop:three-cuts} for $n=3$, on the
model cycle of the level $\mathcal E_{\mathrm{cut}}$ the variables
\eqref{eq:edge-variables} of the edge chart at $p_b^\varepsilon$, before the shift of the
momenta, satisfy
\[
 |j|+|P|+|\psi-\psi_\circ|\le\frac{c_1\,(N_a+2)}{\sqrt{e_{\mathrm{cut}}}}
 +C\,(d+|E-E_*|),
\]
with the corresponding expression for the old walls, together with the derivatives along
the cycle. The variables of the station differ from these by the shift of the momenta,
which is bounded in $C^1$ as stated before \eqref{eq:nodes-cut}; it does not change the
angles. Hence in the variables of the station the left-hand side is at most the left-hand
side of \eqref{eq:nodes-cut} plus $C(d+|E-E_*|)$, respectively $C(\delta+d/\vartheta
+|E-E_*|)$ at the old walls, and by \eqref{eq:nodes-cut} and \ref{O3} it is less than
$\frac12\min(1,\rho_{\mathrm t})$.

The change from the variables of the model to those of the station is the composition of
the affine map of Proposition~\ref{prop:three-cuts}, respectively~\ref{prop:higher-cuts},
with the remainders $\varrho_1$, $\varrho_2$ and with the shift of the momenta; its
derivatives are bounded by a constant $L$ which depends only on the model, on $C_{\mathrm S}$
and, at the old walls, on $\vartheta$. Let $\nu_{\mathrm{cut}}>0$ be so small that the
cycles of the family with levels within $\nu_{\mathrm{cut}}$ of $\mathcal E_{\mathrm{cut}}$
are within $\frac1{8L}\min(1,\rho_{\mathrm t})$ of the cycle of the level
$\mathcal E_{\mathrm{cut}}$, together with their derivatives along the cycles, in the
variables of the model; this is possible because the family is analytic, and
$\nu_{\mathrm{cut}}$ does not depend on $d$ and $E$. On these cycles the bound of the
preceding paragraph holds with $\frac58$ in place of $\frac12$. The solutions of the
suspension of\/ $\fA_2$ stay within $C\xi_{\mathsf H}$ of these cycles in the variables of
the model \textup{(}Proposition~\ref{prop:ring-family}(b)\textup{)}, hence within
$LC\xi_{\mathsf H}$ of them in the variables of the station, and by \ref{O3} this is less
than $\frac18\min(1,\rho_{\mathrm t})$; at the old walls the factor $L$ contains
$1/\sqrt\vartheta$, which is admissible, because $\xi_{\mathsf H}$ is made small in the
last step, after $\vartheta$. Hence these solutions stay in the tube of\/ $\mathfrak T_1$,
with\/ $|j|<1$, and by \ref{T3r} the ring\/ $\fA_2$ lies in the chart\/ $\mathfrak T_1$,
over\/ $|p_1|<1$. Its edges are close in $C^1$ to model cycles, which are graphs over the
weak angle of the edge with small derivatives of the remaining variables, by
Propositions~\ref{prop:ends}(b) and the last assertions of
Theorems~\ref{thm:active}(iv), \ref{thm:wall}(iv); hence their images are graphs over
the angle $a_1$.

The class $c$ is a $\frac12\delta_g$-inner class of\/ $\fA_2$, and its rational rotation
number $M/q$ lies strictly between the rotation numbers of the edges of\/ $\fA_2$, which
are irrational. The corresponding number of the first chart is the rotation number of an
orbit of $f_1$ which lies in the image of\/ $\fA_2$, hence in the set\/ $|p_1|<1$. By
Lemma~\ref{lem:ring-gf}(a) the rotation number of such an orbit lies between
$d\,\mathsf h_1'(-1)-Cd\,\xi_{\mathrm e}'$ and $d\,\mathsf h_1'(1)+Cd\,\xi_{\mathrm e}'$,
where $\xi_{\mathrm e}'$ is the accuracy of the station; hence, by \eqref{eq:edges-rot} and
the continuity of the rotation number, it is the rotation number of a class in $(-2,2)$
of the station. By Lemma~\ref{lem:common-inside}(c), $\gamma$ is the minimizing cycle of
this type of the chart\/ $\mathfrak T_1$, and it is an anchor of the station as in the
proof of Proposition~\ref{prop:edges-neighbours}. Anchors of the family with levels within
$\ell_\circ$ of $\mathcal E_{\mathrm{cut}}$ exist by the last assertion of
Proposition~\ref{prop:models-family}.
\end{proof}

\subsection{The old saddle}\label{ss:nodes-saddle}
The cycles $C_s^\varepsilon$ lie near the cylinder on which the senior pair is at its
saddle. On this cylinder we construct a strip.

\emph{Two active angles.} For the model \eqref{eq:active-H} on the covering of index $N$
we use the variables of Proposition~\ref{prop:ends}(a),
\[
 Y=\frac{z-bx}{N},\qquad p_Y=N\,J,\qquad P_1=I+bJ ,
\]
in which the model is
\[
 \mathsf H=\frac{D}{2N^2}\,p_Y^2+\Bigl(\frac A2\,P_1^2+V(x)\Bigr)
 +\eta\,Z(NY+bx)+\Psi .
\]
This is the form \eqref{eq:models-strip} with\/
$\mathsf h_0=\frac{D}{2N^2}p_Y^2$, $\zeta=(x,P_1)$, $N(\zeta)=\frac A2P_1^2+V(x)$ and
$G_*=\eta Z+\Psi$. The equilibrium of $N$ is the old saddle, and its loops are the two
separatrices of the pendulum, on which $x$ changes by $\pm1$. The conditions (i) and
(iii) of Proposition~\ref{prop:edges-passage} hold for the map\/ $\varpi$ which sends
$(Y,p_Y,x,P_1)$, with $x$ on the line, to the point of the covering with the angles
$z=NY+bx$ and $x$: if\/ $(1,j_\Lambda)$ is a vector of the lattice of the covering, then
$\theta_+=\pm(b-j_\Lambda)/N$. The condition (ii) holds trivially. Let $\rho_s>0$ be so
large that the interval\/ $|p_Y|\le\frac14\rho_s$ contains the values of $p_Y$ on the
cycles $C_s^\pm$, given by Proposition~\ref{prop:ends}(a), and, at a free turn, the value
$2M_\sharp$, where $M_\sharp=8$ for $n=3$ and $M_\sharp=\max(8,M_0^{\mathrm{in}})$ for
$n\ge4$, with the number $M_0^{\mathrm{in}}$ of the inner stations
\textup{(}Section~\ref{ss:nodes-turn}\textup{)}. We apply
Proposition~\ref{prop:models-strip} with\/
$\mathsf P_0=(-\frac12\rho_s-6,\frac12\rho_s+6)$,
$\mathsf P_1=(-\frac12\rho_s-5,\frac12\rho_s+5)$ and\/
$\mathsf C=[-\frac12\rho_s,\frac12\rho_s]$, so that $\varrho_\circ=1$. Its threshold
$\xi_5$, the radius $\rho_{\mathrm{st}}$ of the tube of the twist chart of the strip and
the other numbers of this chart depend only on $A$, $b$, $D$, $V$ and $N$, and not on
$\rho_s$, $\eta$ and $\Psi$; so they are fixed before the strength of the junior row: for
$n=3$ as soon as the data of the senior row are known \textup{(}after the routes at an
old-wall node, right after the strength of the senior row at a free turn\textup{)}, and at
a free turn with $n\ge4$ at the beginning of the step \ref{IV4}. The threshold $\xi_5$
bounds the norm of $G_*=\eta Z+\Psi$ in the variables of the strip and the error of the
chart. The resulting bound for $\eta$ is one more upper bound for the strength of the
junior row in terms of $A$, $b$, $D$, $V$ and $N$, of the kind allowed in the step
\ref{IV3} of Theorem~\ref{thm:prep-three} and in the step \ref{IV4} of
Theorem~\ref{thm:prep-higher}, and it is a part of \ref{O3}; so is the requirement of
Proposition~\ref{prop:nodes-saddle} below that $2c_1r_c(\eta)^2$ be less than
$\frac13\rho_{\mathrm{st}}$. The bound for $\Psi$ is one more smallness condition on the
coefficients of the correction in the step \ref{VI3} for $n=3$; for $n\ge4$ it follows
from\/ $\|\Psi_a\|_{C^{k_0}}\le\eta_a$ \textup{(}step \ref{IV4}\textup{)} if $\eta_a$ is
small, depending on $\xi_5$, $N$ and $b$.

\emph{The wall model.} For the model \eqref{eq:wall-H} the strip is obtained in two steps.
First the senior pair is eliminated by Proposition~\ref{prop:senior}, applied with
$\rho_1\le\frac16$, which gives a restricted chart with the $l$ junior pairs. The bound for
$\rho_1$ makes the first frame injective, as a restricted chart requires: the variables of
that proposition are defined on a lift of the angle $x_1$, two points of the lift with the
same image differ by an integer in $x_1$, and on the set\/ $|x_1|<3\rho_1\le\frac12$ they
coincide. In the variables \eqref{eq:second-scaling} the Hamiltonian of the restricted
chart is, by the remark after that proposition,
\[
 \tfrac12\,\mathsf p\cdot G\,\mathsf p+Z(z)+O(\eta),\qquad
 Z(z)=\kappa_w^2\cos(2\pi z_1)+\sum_{j\ge2}\cos(2\pi z_j),
\]
on every bounded set of\/ $\mathsf p$, provided that the error of the node chart and the
correction are at most $\eta^2$, which is a part of \ref{O3}. This has the form
\eqref{eq:models-strip} with $Y=z_1$, $J=\mathsf p_1$,
$\zeta=(z_\perp-z_*,\mathsf p_\perp)$,
\begin{gather*}
 \mathsf h_0=\tfrac12\,G_{11}\,\mathsf p_1^2,\qquad
 N(\zeta)=\tfrac12\,\mathsf p_\perp\cdot G_{\perp\perp}\mathsf p_\perp
 +\sum_{j\ge2}\bigl(\cos(2\pi z_j)-s_j\bigr),\\
 G_*=\mathsf p_1\,G_{1\perp}\cdot\mathsf p_\perp+\kappa_w^2\cos(2\pi z_1)+O(\eta).
\end{gather*}
By \ref{B1}, which holds for the data \eqref{eq:higher-wall-model} with the tolerance
$\tau$ of the step \ref{II4} \textup{(}Proposition~\ref{prop:higher-walls}\textup{)},
$\|G-\diag(s)\|<\tau$, so $N$ is close to a system of $l-1\ge1$ pendulums
with the signs $s_j$, which has the saddle $\zeta=0$ and, for each $j\ge2$, the loops on
which $z_j$ changes by $\pm1$ and the other pairs stay at their saddles; these loops are
transverse in the level \textup{(}Lemma~\ref{lem:pendulum-product}\textup{)} and persist
for a small tolerance \textup{(}Lemma~\ref{lem:loop-persist}\textup{)}. The conditions
(i) and (iii) of Proposition~\ref{prop:edges-passage} hold with $\theta_+=0$ for the
projection\/ $\varpi$ of the lifted angles $z_\perp$ to their torus. Let
\[
 M_s=\frac{b_+}{\sqrt{\epsilon_w}}+2 .
\]
By \eqref{eq:wall-saddle-end} the cycles $C_s^\pm$ lie in the set\/
$|\mathsf p_1|\le M_s-1$. We apply Proposition~\ref{prop:models-strip} on the restricted
chart, with\/ $\mathsf P_0=(-M_s-2,M_s+2)$, $\mathsf P_1=(-M_s-1,M_s+1)$,
$\mathsf C=[-M_s,M_s]$. In Proposition~\ref{prop:nodes-saddle} we use, besides its
threshold $\xi_5$, the threshold of Lemma~\ref{lem:models-tube} for the set\/
$\mathbb B=\{|z_\perp-z_*|\le\frac14,\ |\mathsf p_\perp|\le1\}$. Both thresholds, and the
numbers of the twist chart of the strip, can be taken the
same for all the matrices $G$ with\/ $\|G-\diag(s)\|\le\tau_0$, where $\tau_0>0$ depends on
$l$ and $s$ only: the system $N$ and its loops depend continuously on $G$
\textup{(}Lemma~\ref{lem:loop-persist}\textup{)}, so the last assertion of
Proposition~\ref{prop:models-strip} applies, and the function $\Phi$, the constant
$c_\Phi$ of the remark after Lemma~\ref{lem:models-tube} and the radius of the tube are
uniform on this set of matrices. These numbers do not depend on $M_s$, and they are fixed
in the step \ref{II4} right after the signs $s$. On the strip and on the set\/ $\mathbb B$
\[
 \|G_*\|_{C^k}\le C\,\bigl(\kappa_w^2+(1+M_s)\,\tau+\eta\bigr),
\]
with an absolute constant $C$. The condition \ref{O5} is: $\kappa_w$ is so small, and then
the tolerance $\tau\le\tau_0$ so small, depending on $l$, $s$, $b_\pm$, $\kappa_w$, that
the first two terms are below a third of the smaller of the two thresholds; this is
compatible with the step \ref{II4}, in which $\tau$ is chosen after $b_\pm$ and
$\kappa_w$, the number $\epsilon_w$, hence $M_s$, depending on these data only. The term
$O(\eta)$ is below a third of the smaller threshold by \ref{O3}: at an old-wall node the
strength is $\eta=\vartheta$, so this is an upper bound for the relative strength in the
step \ref{VIII4}.

\begin{proposition}[the saddle]\label{prop:nodes-saddle}
There is a number $\nu_P>0$, which depends only on the corrected model and on the strip,
with the following property. Under the conditions \ref{O3}, \ref{O5}, if\/ $\Reg$
satisfies the periodic exclusions, then for each sign $\varepsilon$ every anchor of a
$\frac12\delta_g$-inner class of a ring of the twist chart\/ $\mathfrak T_C$ of the saddle
family which satisfies \eqref{eq:ring-gap} and whose levels lie within $\nu_P$ of
$\mathcal E_P$ is an anchor of the strip, that is, an anchor of an interior class of a
rational plateau in the interval\/ $\mathsf C$ of the strip. In particular this holds for
the anchors $\gamma_C$, $\gamma_C'$ of Proposition~\ref{prop:nodes-descent}(b).
\end{proposition}

\begin{proof}
Let\/ $\mathfrak T_1$ be the twist chart of the strip and\/ $\fA_2$ such a ring of\/
$\mathfrak T_C$. The times of the two charts are proportional. The solutions of the
suspension of\/ $\fA_2$ stay within $C\xi_{\mathsf H}$ of cycles of the saddle family with
levels within $\nu_P$ of $\mathcal E_P$. For two active angles these cycles satisfy\/
$|x|+|P_1|\le2c_1r_c^2$ if $\nu_P$ is small, by Proposition~\ref{prop:ends}(a) and the
continuity of the analytic family, and $2c_1r_c^2<\frac13\rho_{\mathrm{st}}$ by \ref{O3};
so for small $\xi_{\mathsf H}$ these solutions lie in the tube of the strip, and\/ $\fA_2$
lies in the chart\/ $\mathfrak T_1$ by \ref{T3r}, respectively by
Proposition~\ref{prop:ring-restricted}(a) at a free turn with $n\ge4$. For the wall model,
by \eqref{eq:wall-saddle-end} the cycles satisfy\/ $|x|+|I+b\cdot J|\le2c_1\eta$, which
is inside the domain of the first elimination for small $\eta$, and\/
$|\mathsf p_\perp|+|z_\perp-z_*|\le\frac1{16}$, if $\nu_P$ is small. By
Lemma~\ref{lem:models-tube} and the remark after it, the solutions of the restricted chart
which stay in the set\/ $|z_\perp-z_*|\le\frac14$, $|\mathsf p_\perp|\le1$ lie in the tube
of the strip; hence, by Proposition~\ref{prop:ring-restricted}(a), the ring\/ $\fA_2$ lies
in the chart\/ $\mathfrak T_1$.

In both cases these cycles are graphs over the angle $Y$ of the strip with bounded slopes.
For two active angles, Proposition~\ref{prop:ends}(a) gives
$|p_Y|\ge\frac9{10}\,|b|Nr_c/|D|>0$ on $C_s^\varepsilon$, and the velocity of the
angle is $\dot Y=\partial\mathsf H/\partial p_Y=Dp_Y/N^2$, because $\eta Z$ and $\Psi$
depend only on the angles; so $\dot Y$ does not vanish on $C_s^\varepsilon$, nor, by
continuity, on the cycles of the saddle family with levels within $\nu_P$ of
$\mathcal E_P$, if $\nu_P$ is small. Hence these cycles are graphs over $Y$, and their
slopes are bounded by a constant which depends on the corrected model, including $N$,
$\eta$ and $\Psi$. For the wall model the bounds of \eqref{eq:wall-saddle-end} hold
together with the derivatives with respect to $z_1=Y$, and by continuity the same is true,
with $\frac1{16}$ in place of $\frac1{32}$, on the cycles of the saddle family with levels
within $\nu_P$ of $\mathcal E_P$, if $\nu_P$ is small. So the edges of\/ $\fA_2$, which are
close in $C^1$ to these cycles, are mapped to graphs over the angle of the strip, if the
number $\epsilon$ of Theorem~\ref{thm:ring-kam} and $\xi_{\mathsf H}$ are small. The
momenta of the points of the image lie in the interior of\/ $\mathsf C$, at a distance at
least one from its ends; hence, by Lemma~\ref{lem:ring-gf}(a) and
Proposition~\ref{prop:ring-classes}(b), the rotation numbers of the orbits of the image
are rotation numbers of classes in the interior of\/ $\mathsf C$. Now
Lemma~\ref{lem:common-inside}(c) applies to every rational rotation number strictly
between those of the edges of\/ $\fA_2$ which is the rotation number of a
$\frac12\delta_g$-inner class of\/ $\fA_2$, as in the proof of
Proposition~\ref{prop:nodes-cut}.
\end{proof}

At a free turn the strip is continued by the edge of the senior row.

\begin{proposition}[the senior edge]\label{prop:nodes-senior}
Let $n=3$ and let $a$ be a free turn. Let $p_b$ be the point of the edge of the senior
row, on the side on which the route continues, with the weak action\/ $|u_b|=8d$
measured from the node. Suppose that the accuracy $\xi_{\mathrm e}'(h_a)$ of the senior
row is so small that $C\,\xi_{\mathrm e}'(h_a)<\frac12\rho_{\mathrm{st}}$, where
$\rho_{\mathrm{st}}$ is the radius of the tube of the strip of the node and $C$ is the
constant of the proof, which depends only on the steps \ref{I3}--\ref{III3} and on the
strength of the senior row. Under the conditions \ref{O2}, \ref{O3}, if\/ $\Reg$ satisfies
the periodic exclusions, the station at $p_b$, with the clock of the node chart, and the
strip have a common anchor.
\end{proposition}

The condition on $\xi_{\mathrm e}'(h_a)$ is one of the decreases of the final accuracy of
Section~\ref{ss:edges-stations}: the radius $\rho_{\mathrm{st}}$ is determined by the data
$A_a$, $b_a$, $D_a$, $V_a$, $N_a$ of the node \textup{(}Section~\ref{ss:nodes-saddle}\textup{)},
which are known after the strength $t_{h_a}$ of the senior row, so the condition is imposed
right after this strength, and it only strengthens the upper bound of \ref{O2} for the
strength of the junior row.

\begin{proof}
By Proposition~\ref{prop:three-edges}(c) and \ref{O2} the point $p_b$ is ordinary, with the
accuracy $\xi_{\mathrm e}'(h_a)$, the error of its edge chart being
$C_0(\|\mathsf W\|+\|B_*\|\|w-w_*\|+t_{l_a})+C_F\sqrt\lambda$. On this side of the node
the harmonics which are removed by the shift of the momenta have divisors at least
$\frac12$ \textup{(}\eqref{eq:edge-divisors} and the fact (i) of
Section~\ref{ss:three-old}\textup{)}, so this shift is $O(d)$. We apply
Lemma~\ref{lem:common-inside} with the strip as the first chart and with a station ring\/
$\fA_2$ of\/ $\mathfrak T(p_b)$. For $n=3$ the unit of the edge chart is $d=\delta$. By
Lemmas~\ref{lem:node-edge} and~\ref{lem:beta}(b), applied to the edge of the senior row,
that is, with the roles of the two pairs of the model exchanged, the weak angle of this
edge is the angle $Y$ of Proposition~\ref{prop:ends}(a), its weak action, measured from
the node in the unit $d$, is $p_Y$, and its strong pair is $(x,P_1)$. Hence the variables
of the edge chart at $p_b$ are $j=p_Y-u_b/d+\varrho_1$, the strong pair $(x,P_1)$ up to
$\varrho_2$, and the weak angle $Y$ up to a constant and $\varrho_3$, where the functions
$\varrho_i$ are bounded with their first derivatives by $C(d+|E-E_*|)$. On the suspension
of\/ $\fA_2$ we have\/ $|j|\le6$, and the strong pair is within $C\xi_{\mathrm e}'(h_a)$
of the saddle in the variables of the edge chart \textup{(}Proposition~\ref{prop:edges-chart}(a)\textup{)}.
Hence $|p_Y|\le15\le\frac12\rho_s$ and\/
$|x|+|P_1|\le C\xi_{\mathrm e}'(h_a)+C(d+|E-E_*|)<\rho_{\mathrm{st}}$, by the hypothesis and
\ref{O3}, so the solutions stay in the tube of the strip; thus\/ $\fA_2$ lies in the strip
chart, its edges are graphs over $Y$, and the momenta of its points are inner classes of
the ring of the strip. The rotation number of a class
$c\in(-2,2)$ of the station is the rotation number of an orbit of\/ $\fA_2$; its image is
an orbit of the strip chart with\/ $|p_Y|\le15$, whose rotation number is, by
Lemma~\ref{lem:ring-gf}(a) and Proposition~\ref{prop:ring-classes}(b), that of a class of
the strip in $(-16,16)\subset\mathsf C$. Lemma~\ref{lem:common-inside}(c), applied to a rational rotation number
of a class in $(-2,2)$ of the station, gives a common minimizing cycle, which is an anchor
of both.
\end{proof}

\subsection{Free turns for $n\ge4$}\label{ss:nodes-turn}
At a free turn $a$ with $n\ge4$ all the preceding constructions are carried out inside the
first graph of Proposition~\ref{prop:turn-graph}, in the units $\Delta=\varkappa_ad$ of the
active system: the model chart is the restricted chart of
Section~\ref{ss:nodes-charts}, and Propositions~\ref{prop:nodes-descent},
\ref{prop:nodes-saddle} apply to it without changes. The two edges of the turn are
described, inside the first graph, by the active system up to the distance $w_1$ from the
node, and outside the distance $u_\bullet$ by the edge charts of
Section~\ref{sec:edges}, whose strong pairs include the common ones. It remains to
describe the part of each edge inside the first graph and its junction with the outer
chart.

For the inner part of the two edges we use Lemma~\ref{lem:turn-ends} with a number
$M_0^{\mathrm{in}}$ in place of $M_0$, the \emph{number of the inner stations}; it is not
the number $M_0$ of Theorem~\ref{thm:prep-higher}. By Lemma~\ref{lem:turn-ends}, at a point
$v_\bullet$ of one of the two edges with $M_0^{\mathrm{in}}\Delta\le|v_\bullet|\le w_1$ the
active system is brought by a shift of the momenta, of size at most
$C\Delta/|v_\bullet|\le C/M_0^{\mathrm{in}}$ in $C^{r+2}$, to the form
\[
 \frac{\mathsf h_c'(v_\bullet)\cdot\mathsf p_1}{\Delta}
 +\tfrac12\,\mathsf p_1\cdot\mathsf h_c''(v_\bullet)\,\mathsf p_1
 +\mathsf m_c(v_\bullet)\,W_e(e\cdot\hat Y)+G ,
\]
with an error $G$ which is small with $1/M_0^{\mathrm{in}}$ and with the right-hand side of
\eqref{eq:turn-bounded}. In the coordinates of the two active pairs in which the strong
angle is $\psi=e\cdot\hat Y$ and the weak one is $e_w\cdot\hat Y$, this is the form of
Proposition~\ref{prop:edge-graph} for one strong pair, with the strong potential
$\mathsf m_cW_e$. Its saddle $\psi_e$ is the point of the absolute maximum of the
corresponding function \eqref{eq:higher-turn-ends}, and its loops are the two
separatrices. At the node the product
$(e\cdot\mathsf h_c''(v_\bullet)\,e)\,W_e''(\psi_e)$ is negative by the normalization of
the model, so it is negative and bounded away from zero for\/ $|v_\bullet|\le w_1$ if
$w_1$ is small, and the constants of these charts are the same for all the points
\textup{(}Section~\ref{ss:turn-ends}\textup{)}. We call the point $v_\bullet$ with this
chart an \emph{inner station}, and define its twist chart on the restricted chart, its
station rings, anchors and passages as in
Sections~\ref{ss:edges-chart}--\ref{ss:edges-stations}, with $\Delta$ in place of $d$ and
with the restricted chart in place of the reduced one. The passages of the inner stations
are those of Corollary~\ref{cor:edges-passage} for these charts: passages for a product
system with one strong pair, for which the map\/ $\varpi$ of
Proposition~\ref{prop:edges-passage} is the projection of the lifted strong angle
$\psi=e\cdot\hat Y$ to its circle, combined with a shift of the weak angle, as for the
edges. The shifts of Lemma~\ref{lem:turn-ends} play the role of the shifts of the momenta
in Lemma~\ref{lem:edges-transition}. Let $\xi_{\mathrm e}^{\mathrm{in}}$,
$\xi_{\mathrm e}'^{\,\mathrm{in}}$ and $\rho_{\mathrm t}^{\mathrm{in}}$ be the numbers of
Proposition~\ref{prop:edges-chart} and Corollary~\ref{cor:edges-passage} for the inner
stations, the second one decreased as in Section~\ref{ss:edges-stations}. The inner
stations are ordinary, in the sense of Definition~\ref{def:edges-ordinary}, with the
accuracy $\xi_{\mathrm e}'^{\,\mathrm{in}}$, if $C/M_0^{\mathrm{in}}$ and the
right-hand side of \eqref{eq:turn-bounded} are small compared with it; this is the part of
\ref{O2} which concerns the inner stations.

\emph{The order.} The number $M_0^{\mathrm{in}}$ is chosen in the step \ref{IV4} after the
strength $\eta_a$ and before the cut $e_a$, because the cut must lie beyond the inner
stations \textup{(}\ref{O4}\textup{)}, while the correction $\Psi_a$ is chosen after the
cut. So the numbers on which $M_0^{\mathrm{in}}$ depends must be the same for all the
corrections which are admitted in the step \ref{IV4}, that is, for all real functions
$\Psi$ on $\T^2$ in the class $\mathcal K_a=\{\|\Psi\|_{C^{k_0}}\le\eta_a\}$
\textup{(}Remark~\ref{rem:higher-class}\textup{)}. This is so, for the following reasons.
\begin{itemize}[leftmargin=*]
\item By Lemma~\ref{lem:turn-ends}, its constants $C_\rho$, $M_\rho$ and the constant $C$
of the shift depend on the potential of the active system only through a bound for its norm
in $C^{r+6}$, which is the same on $\mathcal K_a$, and otherwise only on $r$, $\rho$, $c_0$
and on bounds for $|\mathsf m_c|$ and $\|\mathsf h_c''\|$, which do not depend on the
correction; $c_0=c/|e|$ depends only on the matrix\/ $\mathsf D_c$ and on the class $e$.
\item The numbers of the inner stations depend on their strong systems, with the
potentials $\mathsf m_c(v)W_e$ and $\mathsf m_c(v)W_{e'}$, and $W_e$, $W_{e'}$ contain the
parts $\Psi_a^{(1)}$, $\Psi_a^{(2)}$ of the correction of
\eqref{eq:higher-turn-ends}. The closure of\/ $\mathcal K_a$ in $C^{k_{\mathrm K}+18}$ is
compact, because $k_0\ge k_{\mathrm K}+40$. For every $\Psi$ in this closure the Fourier
coefficients satisfy $|\widehat\Psi_k|\le\eta_a(2\pi|k|_\infty)^{-k_0}$, $k\ne0$, since the
norm of $C^{k_0}$ bounds the derivative of order $k_0$ in each coordinate; hence the parts
$\Psi^{(1)}$, $\Psi^{(2)}$ of\/ $\Psi$, defined as in \eqref{eq:higher-turn-ends}, differ
from constants by at most $2\eta_a(2\pi)^{m-k_0}\zeta(k_0-m)<10^{-17}\eta_a$ in $C^m(\T)$,
$m\le k_{\mathrm K}+18$.
So the functions \eqref{eq:higher-turn-ends} have unique maxima, at which their second
derivatives differ from those for $\Psi=0$ by factors $1+O(10^{-17})$, and the inner
strong systems, with their saddles and their loops, form a compact family over the points
of the two edges with\/ $|v|\le w_1^{(0)}$, the energies of $\cI$ and the closure of\/
$\mathcal K_a$; on it the saddles are uniformly nondegenerate and the loops depend
continuously. The constants of Proposition~\ref{prop:edge-graph} are locally uniform by
its last assertion, those of Proposition~\ref{prop:ring-normal} because
Theorem~\ref{thm:hyp} admits a deviation of the linear part, and those of
Proposition~\ref{prop:edges-passage} by its last assertion; by a finite covering of the
compact family, $\xi_{\mathrm e}^{\mathrm{in}}$, $\xi_{\mathrm e}'^{\,\mathrm{in}}$,
$\rho_{\mathrm t}^{\mathrm{in}}$, the width of the inner charts and the constants of
their twist charts can be taken the same for the whole family.
\end{itemize}
These numbers depend only on $\eta_a$ and on the data which precede it. They are fixed
for\/ $|v_\bullet|\le w_1^{(0)}$, with the preliminary number $w_1^{(0)}$ of the free turn,
and they remain valid for every $w_1\le w_1^{(0)}$, because the functions $\mathsf h_c$,
$\mathsf m_c$ are intrinsic to the active system and are only restricted
\textup{(}Section~\ref{ss:turn-ends}, Remark~\ref{rem:turn-order}\,(1)\textup{)}. Thus in the
step \ref{IV4} the order is: the strength $\eta_a$; the numbers of the inner stations; the
number $M_0^{\mathrm{in}}$; the cut $e_a$, with the lower bounds of \ref{O4}; the
correction $\Psi_a$ in\/ $\mathcal K_a$.

The part of the senior edge with\/ $|v_\bullet|<M_0^{\mathrm{in}}\Delta$ is covered by the
strip of Section~\ref{ss:nodes-saddle}, whose interval contains the weak actions up to
$2M_\sharp$ in the unit $\Delta$; the part of the junior edge with\/
$|v_\bullet|<M_0^{\mathrm{in}}\Delta$ lies inside the cut, by the condition \ref{O4}.

\begin{proposition}[the two edges of a free turn]\label{prop:nodes-turn}
Let $n\ge4$ and let $a$ be a free turn. Under the conditions \ref{O2}, \ref{O3}, if\/
$\Reg$ satisfies the periodic exclusions:
\begin{enumerate}[label=\textup{(\alph*)},leftmargin=*]
\item Propositions~\ref{prop:edges-neighbours}, \ref{prop:nodes-cut} and
\ref{prop:nodes-senior} hold for the inner stations, with $\Delta$ in place of $d$: two
inner stations of one edge at a distance at most $\Delta$ have a common anchor; the inner
station of the junior edge at the point of the cut has the anchors of the family
$\gamma^\varepsilon$, respectively $\gamma^\varepsilon_{\mathrm{out}}$, with levels within
$\ell_\circ$ of $\mathcal E_{\mathrm{cut}}$, among its anchors, if $\ell_\circ$ is small;
and the inner station of the senior edge at the distance $M_\sharp\Delta$ from the node has
a common anchor with the strip.
\item Let $p_b$ be a point of one of the two edges at the distance $u_\bullet$ from the
node. The station at $p_b$ of the edge chart of Section~\ref{sec:edges}, with the unit
$d$ and with the clock of the node chart, and the inner station at the same point have a
common anchor.
\end{enumerate}
\end{proposition}

\begin{proof}
(a) The proofs of the three propositions use only the form of the Hamiltonian of the
chart, the estimates of the position of the cycles of the model, and
Lemma~\ref{lem:common-inside}; they apply to twist charts on a restricted chart by
Proposition~\ref{prop:ring-restricted}. The transition between two inner stations is that
of Lemma~\ref{lem:edges-transition}, applied to the function\/ $\mathsf h_c$ of the active
system; the comparison of the node variables with those of an inner station is
Lemma~\ref{lem:node-edge} for the active system, with $\delta=d=\Delta$, whose proof uses
only a critical branch of a function of the actions with an invertible second derivative
in the strong action, which $\mathsf h_c$ has; and the twist and the vector $\beta$ are
given by Lemma~\ref{lem:beta}(b) for the form $\frac12j\cdot\mathsf D_cj$. At the cut the
shift of Lemma~\ref{lem:turn-ends} is not small with $\Delta$: it is at most
$C\Delta/|v_\bullet|$, and $|v_\bullet|$ is of the order of $\Delta N_a|I_{a,\varepsilon}|$
there, so it is bounded in $C^1$ by $C_{\mathrm S}/(N_a|I_{a,\varepsilon}|)$, where
$C_{\mathrm S}$ depends on the potential of the active system only through a bound for its
norm in $C^{r+6}$. As in Proposition~\ref{prop:nodes-cut}, this term
is added to the left-hand side of the analogue of \eqref{eq:nodes-cut}, in which
$\rho_{\mathrm t}$ is replaced by $\rho_{\mathrm t}^{\mathrm{in}}$. The cut satisfies this
analogue and the inequality $N_a|I_{a,\varepsilon}|\ge M_0^{\mathrm{in}}+1$; these are lower
bounds for $e_a$ in the step \ref{IV4}, after the strength, the numbers of the inner
stations and $M_0^{\mathrm{in}}$, and they are a part of \ref{O4}. The bound for $\eta_a$
required by the strip is imposed in the same step, before the numbers of the inner
stations; it does not depend on $M_0^{\mathrm{in}}$, because the threshold of the strip does
not depend on its length. Finally, as in Proposition~\ref{prop:nodes-senior}, the accuracy
$\xi_{\mathrm e}'^{\,\mathrm{in}}$ is so small that $C\xi_{\mathrm e}'^{\,\mathrm{in}}$ is less
than half the radius of the tube of the strip; this is one more decrease of the kind of
Section~\ref{ss:edges-stations}, made with the numbers of the inner stations, after which
$M_0^{\mathrm{in}}$ is chosen.

(b) We apply Lemma~\ref{lem:common-inside} with the twist chart of the inner station as
the first chart and with a thin ring\/ $\fA_2$ of the twist chart\/ $\mathfrak T(p_b)$ of
the outer station. The edges of\/ $\fA_2$ are circles of Theorem~\ref{thm:ring-kam},
applied at the two points $\pm\frac14\varkappa_a$ with $\varrho=\frac18\varkappa_a$,
$\gamma_{\mathrm K}=\frac12$ and $\epsilon=\frac1{32}\varkappa_a$, and we take
$\delta_g=\frac18\varkappa_a$ for this ring. The strong system of the outer chart has the
saddle of Lemma~\ref{lem:outer-saddle}, with one exponent of order $\varkappa_a$; so the
thresholds of the outer station and of this ring depend on $\varkappa_a$. The accuracy
$\xi$ and the last step of the preparation are chosen after $\varkappa_a$
\textup{(}Remark~\ref{rem:turn-order}\textup{)}, and these thresholds are a part of
\ref{O2} and \ref{O3}. The times of the two charts are proportional to the angle of one
clock.

By Lemma~\ref{lem:outer-branch} the two charts describe the same critical branch, with
the same weak frequency and the same twist, and by \eqref{eq:outer-potential} and
Lemma~\ref{lem:outer-saddle} the saddle of the strong system of the outer chart is the
point where the common pairs are at their saddle and the strong active angle is at the
saddle $\psi_e$ of\/ $\mathsf m_cW_e$. Let $\xi_{\mathsf o}$ be the error of the outer
chart, and let $\xi_{\mathsf o}'=C_{\mathsf o}\xi_{\mathsf o}$, where $C_{\mathsf o}$ is the
constant $C$ of Proposition~\ref{prop:edges-chart}(a) for the outer charts; it depends on
$\varkappa_a$ through the small exponent of the outer saddle. On the suspension of\/
$\fA_2$ the strong pairs of the outer chart are within $\xi_{\mathsf o}'$ of this saddle,
and the weak action is within $\frac12\varkappa_a$ of that of $p_b$, in the unit $d$. The
variables of the turn \textup{(}Proposition~\ref{prop:turn-first}\textup{)} are centred at
the critical surface and not at the point $p_b$, and the two normal forms differ by changes
of the variables of the size of their errors. Hence in the variables of the turn the common
pairs are within $C(\xi_{\mathsf o}'+\varkappa_a+\xi_{\mathsf H})$ of their saddle, where
$\xi_{\mathsf H}$ stands for the errors of Section~\ref{sec:freeturn}. For small
$\varkappa_a$ and small errors this is less than the radius $\rho_2$ of
Proposition~\ref{prop:turn-graph}(a), which does not depend on $\varkappa_a$, and these
solutions lie on the first graph. In the unit $\Delta=\varkappa_ad$ of the inner chart their
weak actions are within $\frac12$ of that of the point. The strong active angle is within
$C(\xi_{\mathsf o}'+\varkappa_a^4)$ of $\psi_e$, and the strong active momentum within
$C(\xi_{\mathsf o}'/\varkappa_a+\varkappa_a^3)$ of its value at the saddle, up to the shift
of Lemma~\ref{lem:turn-ends}, of size $C/(c_0M_0^{\mathrm{in}})$, and to the errors of the
inner chart; the terms with $\varkappa_a^4$ and $\varkappa_a^3$ come from the canonization
of the first graph \textup{(}Proposition~\ref{prop:turn-graph}(b)\textup{)}. The radius
$\rho_{\mathrm t}^{\mathrm{in}}$ of the tube of the inner station is determined by the
active model and does not depend on $\varkappa_a$. So, if $1/M_0^{\mathrm{in}}$,
$\varkappa_a$, the errors and the ratio $\xi_{\mathsf o}'/\varkappa_a$ are small, in this
order, the solutions stay in this tube, and by Proposition~\ref{prop:ring-restricted}(a)
the ring\/ $\fA_2$ lies in the chart of the inner station, over\/ $|p_1|<1$.

The map $\tau$ of Section~\ref{ss:common-clock} is described as follows. The weak actions
of the two charts are proportional: $p_1=p_2/\varkappa_a$ up to a constant and up to the
shifts of the momenta. The weak angle of the inner chart is
$e_w\cdot\hat Y+L_{\mathrm{in}}\,(\psi-\psi_e)$, and that of the outer chart is
$y_w+L_{\mathrm{in}}\,(\psi-\psi_e)+L_x\cdot x$, where $(L_x,L_{\mathrm{in}})$ is the
derivative with respect to the weak action of the critical branch
$a=\chi(v)$, $e\cdot\mathsf h_c'(v)=0$ of Lemma~\ref{lem:outer-branch}. On the graph of
the outer chart $x$ is a function which is small in $C^1$
\textup{(}Proposition~\ref{prop:edges-chart}(a)\textup{)}, and $\hat Y$ differs from the
angles of the node chart by a function small in $C^1$
\textup{(}Proposition~\ref{prop:turn-graph}(b)\textup{)}. Thus $\tau$ differs by a map
which is small in $C^1$ from the map
$(a_2,p_2)\mapsto(a_2+\mathrm{const},\,p_2/\varkappa_a+\mathrm{const})$. It sends the edges
of\/ $\fA_2$, whose slopes are at most $\frac1{32}\varkappa_a$, to graphs with slopes less
than $\frac1{16}$, and $\varepsilon_\tau=1$, $k_\tau=0$ as in the proof of
Proposition~\ref{prop:edges-neighbours}.

Let $M/q$ be a rational number strictly between the rotation numbers of the edges of\/
$\fA_2$ which is the rotation number of a class $c$ of the outer chart with\/
$|c|\le\frac1{16}\varkappa_a$; such classes are $\frac12\delta_g$-inner classes of\/
$\fA_2$. The image of an orbit of\/ $\fA_2$ is an orbit of the inner chart with\/
$|p_1|<1$, so by Lemma~\ref{lem:ring-gf}(a) and \eqref{eq:edges-rot} for the inner station
the number $M/q$ is the rotation number of a class in $(-2,2)$ of the inner station.
Lemma~\ref{lem:common-inside}(c) gives a common minimizing cycle. It is an anchor of the
inner station; and it is an anchor of the outer station, because the minimizing cycle of
a given type of the chart\/ $\mathfrak T(p_b)$ does not depend on the ring and\/ $|c|<2$.
In both charts the plateaux have interior classes in the corresponding intervals, as in
the proof of Proposition~\ref{prop:edges-neighbours}.
\end{proof}

In (b) the error of the outer chart is restricted by the tubes of the inner charts only
through the quantity $C_{\mathsf o}\xi_{\mathsf o}/\varkappa_a$, where $C_{\mathsf o}$
depends only on $\varkappa_a$ and on the data which precede it; this quantity is small
because the accuracy and the last step of the preparation are chosen after $\varkappa_a$.
The opposite inclusion,
of a ring of the inner station into the tube of the outer chart, is not used: the radius
of that tube depends on $\varkappa_a$ through the small exponent of the outer saddle,
while the first graph deviates from the saddle of the common pairs by a quantity of order
$\varkappa_a^2$.

\subsection{The chains along a route}\label{ss:nodes-chains}
We collect the constructions.

\begin{definition}\label{def:nodes-system}
A \emph{system of passages} for the route $\mathfrak r$ on the level $\Lambda_{F,E}$ is a
finite collection of passages in the sense of Definition~\ref{def:ps-passage}, for twist
charts in $\Reg$ or on restricted charts of\/ $\Reg$, and of arrows in the sense of
Section~\ref{ss:models-arrow}. The level \emph{has no violations} for the system if\/
$\Reg$ satisfies the periodic exclusions \ref{Pe1}--\ref{Pe3}, every passage of the system
satisfies \ref{M1}--\ref{M4}, \ref{K1}, \ref{K2}, and every arrow of the system satisfies
\ref{K1}, \ref{K2} in the local sense of Section~\ref{ss:models-arrow}. For two stations
of the route, a system is \emph{admissible} if it consists of:
\begin{enumerate}[label=\textup{(\roman*)},leftmargin=*]
\item the passages of Theorem~\ref{thm:edges-chain} for the parts of the edges between
the two stations, between a station and a node, and between two consecutive nodes, taken
between the stations of the junctions described in this section, for finite sets of
stations as in that theorem, and the analogous passages for the inner stations of the
free turns with $n\ge4$ \textup{(}Section~\ref{ss:nodes-turn}\textup{)};
\item for every node between the two stations, and for each sign $\varepsilon$ which
occurs, the passages and the arrows of Proposition~\ref{prop:nodes-descent} and the
passage of the strip of Section~\ref{ss:nodes-saddle}.
\end{enumerate}
The \emph{first} and the \emph{last station} of the route are stations whose points lie on
the first, respectively on the last, segment of the route, in $D_1$, respectively in $D_2$,
at a positive distance from the complements of these balls, and are neither nodes nor fold
points; these points are the continuations to the level $E$ of two fixed points of these
segments, which are chosen with the routes \textup{(}condition \ref{O7}\textup{)}. A system of
passages for a route without fold points is \emph{admissible for the route} if it is
admissible for its first and its last station. For a route with fold points the admissible
systems for the route are defined in Section~\ref{ss:fo-exclusions}, by means of the same
first and last station.
\end{definition}

An admissible system is not unique: the stations of the edges, the loops, the sections,
which may be taken in arbitrarily small neighbourhoods of any point of a loop at which the
velocity of an angle does not vanish, the windows of the families and the rectangles of the
arrows can be chosen in many ways. Every choice made as described is admissible; in
particular, on the parts of the edges, every finite set of stations as in
Theorem~\ref{thm:edges-chain}, with any passages of Corollary~\ref{cor:edges-passage}, may be
used.

The points of the first and of the last station are ordinary under the conditions
\ref{O2}: their twist is at least $b_0$, because they lie outside the neighbourhoods of the
fold points of \ref{O7}, and they lie outside the parts of the arcs near the nodes which are
excepted in the remark after Definition~\ref{def:edges-ordinary}, if $\lambda$ is small and
if the distances $u_\bullet$ of the outer cuts of the free turns with $n\ge4$ are smaller
than their distances from the free turns; the latter is an upper bound for $u_\bullet$ of
the kind allowed in Theorem~\ref{thm:prep-higher}. Their anchors lie over the
$Cd$-neighbourhoods of their points, hence in\/ $\T^n\times D_1$, respectively in\/
$\T^n\times D_2$, if the amplitude is small.

\begin{theorem}[chains along a route]\label{thm:nodes-chains}
Let the choices of Theorem~\ref{thm:prep-three}, respectively
Theorem~\ref{thm:prep-higher}, be made with the conditions \ref{O1}--\ref{O5}, let
$F\in\Sect(O,\bar a)$, $E\in\cI$ and $\varrho\in\{1,2\}$. Let two stations of the route
$\mathfrak r^\varrho$ be given such that the part of the route between their points
contains no fold point and all the points of this part which are not close to the nodes,
in the sense of Definition~\ref{def:edges-ordinary} and the remark after it, have a twist
at least $b_0$. Then admissible systems of passages exist, and for every admissible system
for which the level has no violations, every anchor of the first station is joined to
every anchor of the second one by a chain in $\Reg^\varrho$.
\end{theorem}

\begin{proof}
The part of the route between the two points consists of parts of edges, all of whose
points are ordinary, separated by the excepted neighbourhoods of the nodes. On every part
of an edge any two stations have chain-connected anchors by
Theorem~\ref{thm:edges-chain}, also for the inner stations of a free turn with $n\ge4$,
and by Proposition~\ref{prop:nodes-turn}(b) at the transition between the inner and the
outer stations. It remains to pass through a node \textup{(}Figure~\ref{fig:node-chain}\textup{)}.

\emph{An old-wall node.} The route follows one edge, which is the edge of the junior rows
on both sides of the node. The stations at the points $p_b^+$ and $p_b^-$ of
Section~\ref{ss:nodes-cuts} lie on the two sides. By Proposition~\ref{prop:nodes-cut} the
station at $p_b^\varepsilon$ has an anchor which is an anchor of the family of the model
with the sign $\varepsilon$. By Proposition~\ref{prop:nodes-descent} this anchor is joined
by chains, in both directions, to the anchors $\gamma_P$, $\gamma_P'$; there are links
from $\gamma_P$ to $\gamma_C$ and from $\gamma_C'$ to $\gamma_P'$; and by
Proposition~\ref{prop:nodes-saddle} the cycles $\gamma_C$, $\gamma_C'$ are anchors of the
strip. By Proposition~\ref{prop:models-strip}(c) any two anchors of the strip are joined
by chains. Hence an anchor of the station at $p_b^+$ is joined by a chain to an anchor of
the station at $p_b^-$: through $\gamma_P$, $\gamma_C$, the strip, the cycle $\gamma_C'$
of the sign $-$ and the cycle $\gamma_P'$ of the sign $-$. The chain in the opposite
direction is obtained in the same way, with the roles of the two signs exchanged.

\emph{A free turn.} One of the two segments which meet at the turn has the junior row and
the other the senior one. On the junior side the route arrives at the point
$p_b^\varepsilon$ for one of the signs, which is determined by the side of the node. As
above, an anchor of the station at this point, or of the inner station for $n\ge4$, is
joined by chains in both directions to anchors of the strip. By
Proposition~\ref{prop:nodes-senior}, respectively
Proposition~\ref{prop:nodes-turn}(a), the strip has a common anchor with the station of the
senior edge at the indicated distance from the node. This gives the chains between the
stations on the two sides of the turn.

In each case the passages and the arrows which have been used belong to the admissible
system, and the links have been obtained from Theorem~\ref{thm:ps-links} and
Proposition~\ref{prop:models-arrow} under the hypothesis that the level has no violations.
The existence of admissible systems is the content of the constructions.
\end{proof}

\input{figures/fig-node-chain}

\begin{proof}[Proof of Theorem~\ref{thm:dyn-main}]
Let the route have no fold points, and let an admissible system for the route
\textup{(}Definition~\ref{def:nodes-system}\textup{)} be given for which the level has no
violations. The twist bound $b_0$ is that of \ref{O7}; since the route has no fold points,
the twist is at least $b_0$ along the whole route. By the remarks after
Definition~\ref{def:nodes-system} the first and the last station of the route are
stations, and their anchors are cycles in $\T^n\times D_1$, respectively in
$\T^n\times D_2$, for small amplitudes. The system is admissible for these two stations,
so by Theorem~\ref{thm:nodes-chains} there is a chain in $\Reg^\varrho$ from an anchor of
the first station to an anchor of the last one. By Theorem~\ref{thm:dyn-orbit}, applied
with open sets $\mathcal V_0\subset\T^n\times D_1$ and $\mathcal V_N\subset\T^n\times D_2$
which meet the first and the last cycle of the chain, there is an orbit in $\Reg^\varrho$
which passes from $\T^n\times D_1$ to $\T^n\times D_2$.
\end{proof}

\begin{remark}\label{rem:nodes-final}
\begin{enumerate}[label=\textup{(\arabic*)},leftmargin=*]
\item \emph{Folds.} If the route has fold points, the theorem gives the chains along the
parts between them, up to the outer stations of the folds
\textup{(}Section~\ref{ss:fo-exclusions}\textup{)}. Part~VII shows that for
the energies of the set $M_F$ there are stations on the two sides
of every fold point whose anchors form transfer pairs across the fold; together with
Theorems~\ref{thm:nodes-chains} and~\ref{thm:dyn-orbit} this gives condition \ref{C2} in
general.
\item \emph{What is fixed and when.} The thresholds of this part depend on the objects of
the preparation in the order described in Section~\ref{ss:dyn-order}. The stations, the
rings, the chains and the orbit are chosen for a given perturbation and a given energy;
their number and the constants of Sections~\ref{sec:passage} and~\ref{sec:dyn-models}
which describe the minima are not uniform.
\item \emph{The exclusions.} The periodic exclusions are properties of the level in the
regular domain. The exclusions \ref{M1}--\ref{M4}, \ref{K1}, \ref{K2} refer to the
passages and the arrows of an admissible system; they are conditions on the intersections
of the invariant manifolds of the rings near the loops of the edges and of the strips and
near the homoclinic orbits and the connections of the models, and on the compositions of
the corresponding correspondences with the steps. In Part~VIII it is shown that, for a
level outside the zero sets of countably many exclusion charts, an admissible system
without violations exists for at least one of the two routes.
\end{enumerate}
\end{remark}

\part{Folds}\label{part:folds}
\IfFileExists{sections/39-fold-setting.tex}{\section{Folds: the setting and the results}\label{sec:fold-setting}

A route may contain fold points: points of an edge at which the twist of the edge, the
derivative of the weak frequency along the edge, vanishes. In Part~VI the stations of an
edge were placed at points where the twist is bounded away from zero, and the chains of
anchors were constructed along the parts of a route which contain no fold point. In this
part we treat the folds. We prove the theorem on invariant circles which was used in
Part~VI, we show that for most energies of the interval\/ $\cI$ the level carries, at every
fold of the two routes, an invariant annulus through the fold, and we prove that under
the exclusion hypotheses the orbits pass from one side of a fold to the other. This
completes the proof of the conditions \ref{C1} and \ref{C2} of
Section~\ref{sec:reduction}.

\subsection{The two difficulties}\label{ss:fo-problem}
Let $p_f$ be a fold point of an edge segment $(\Pi,\seg)$ of a route, in a clock chart
adapted to\/ $\Pi$. By Lemma~\ref{lem:edge-fold}\,(b),\,(d) the weak frequency $\Omega(J,E)$ of the
edge, as a function of the weak action $J$, has on the levels $E$ close to $E_*$ a
nondegenerate critical point $J_f(E)$; the value $\omega(E)=\Omega(J_f(E),E)$ is the
\emph{fold frequency}, and $\omega'(E)\ne0$. Near a point of the edge with $J\ne J_f(E)$ the
return map of the invariant graph over the weak pair is a twist map, with the twist
$d\,\partial_J\Omega$ in the unit $d$ of the action. At $J=J_f(E)$ the twist vanishes and
changes sign. Two things fail there.

First, the rotation numbers of the invariant circles of the return map on the two sides
of the fold take the values on one side of $\omega(E)$ only, and a circle with the
rotation number $\omega(E)$ itself would separate the two sides. An orbit which moves
along the edge must cross the place of this circle. An invariant circle with zero twist
exists only on special levels: if $\beta$ is a Diophantine number, a circle with the
rotation number $\beta$ and with vanishing mean twist exists on the level
\[
 E=g\bigl(\beta+d^2z(\beta)\bigr),\qquad g=\omega^{-1},
\]
where $z(\beta)$ is a bounded correction which is found together with the circle
\textup{(}Theorem~\ref{thm:ft-circle}\textup{)}. On every level close to $E_*$ there is an
invariant annulus between two invariant circles which lie on the two sides of the fold, the
\emph{fold ring} \textup{(}Proposition~\ref{prop:fc-ends}\,(d), Figure~\ref{fig:fold-ring}\textup{)}. On a \emph{tuned}
level the structure inside it is as simple as possible: the fold ring contains the
\emph{central circle}; in suitable coordinates the twist of the return map has one sign on
one side of the central circle and the opposite sign on the other side
\textup{(}Figure~\ref{fig:central-chart}\textup{)}; and the central
circle is a limit of invariant circles from both sides
\textup{(}Theorem~\ref{thm:ft-ring}\textup{)}. The energy is one for the whole level,
while the folds are several; the tuned energies of the different folds are brought
together in Section~\ref{sec:fold-energy}.

Second, the method of Part~VI does not apply to the passage of the central circle. There
an orbit crossed an invariant circle of a twist map by leaving the annulus along a
homoclinic loop of the strong system; the existence of the corresponding heteroclinic
orbit was proved by a variational argument which uses the twist in an essential way
\textup{(}Section~\ref{sec:passage}\textup{)}. At the fold we argue by contradiction. If
the orbits which arrive at the fold could not be continued beyond it, there would be an
invariant circle of the fold ring, the \emph{barrier}, which no orbit crosses in the
required direction through the loop. The points of the section of the loop whose past,
respectively future, follows the barrier form two Lagrangian tori in the cotangent bundle
of a two-dimensional torus. They have the same periods, so after a translation both are
exact. A theorem of symplectic topology then prevents their intersections from being
removed by independent small deformations near the different parts of the intersection;
on the other hand the impossibility of crossing the barrier allows us to construct such
deformations.

\subsection{The results}\label{ss:fo-results}
The first result is the theorem on invariant circles of the steps of twist charts,
Theorem~\ref{thm:ring-kam}, which is proved in Section~\ref{sec:kam} together with its
variant for a map with vanishing mean twist depending on a parameter
\textup{(}Theorem~\ref{thm:km-fold}\textup{)}. Both are theorems on exact maps of an
annulus of finite smoothness. They are proved by a Newton iteration, without a KAM theorem
from the literature; the external results which the proof uses are the theorems of Jackson
and Bernstein on trigonometric approximation and the theorem on the differentiable
dependence of solutions on the initial data \textup{(}see
Section~\ref{ss:fin-structure}\textup{)}.

The second result is condition \ref{C1}.

\begin{theorem}[the preparation]\label{thm:fo-C1}
Let $n\ge3$, and let the choices of Theorem~\textup{\ref{thm:prep-three}}, respectively of
Theorem~\textup{\ref{thm:prep-higher}}, be made with the conditions of
Sections~\textup{\ref{ss:dyn-order}} and~\textup{\ref{ss:fo-order}}. Then for every
$F\in\Sect(O,\bar a)$ there is a compact set $M_F\subset\cI$ with\/
$|M_F|>\frac34|\cI|$ such that every $E\in M_F$ is tuned for every fold of the two routes.
On the level $\Lambda_{F,E}$, $E\in M_F$, the two routes have the normal forms of Part~V at
the nodes and on the edges and the stations of Part~VI, and at every fold: the fold chart
with its fold ring, the central circle, the central chart and the approximating circles,
the stations near the fold, the end stations at the two cuts of the fold strip, which have
common anchors with the fold chart if\/ $\Reg^\varrho$ satisfies the periodic exclusions, and
the fold passages through the loops of the strong systems.
\end{theorem}

This is Corollary~\ref{cor:fe-C1}. The ``prepared routes'' of \ref{C1} are the routes with
these objects; the ``choices of local constructions'' are the systems of passages of
Section~\ref{ss:fo-exclusions}, and the ``violations'' are the failures of the exclusion
hypotheses for these systems.

The third result is the passage of a fold.

\begin{theorem}[the passage of a fold]\label{thm:fo-transfer}
Under the hypotheses of Theorem~\textup{\ref{thm:fo-C1}} let $F\in\Sect(O,\bar a)$,
$E\in M_F$, let a fold of the route $\mathfrak r^\varrho$ and a fold passage for it be
given, and suppose that the regular domain $\Reg^\varrho$ satisfies the periodic
exclusions \ref{Pe1}--\ref{Pe3} and that the fold passage satisfies the exclusions
\ref{M1}--\ref{M4}, \ref{K1}, \ref{K2} and \ref{M5}. Then for each of the two orders of
the ends of the fold there are an anchor $\gamma_P$ of the end station at the first end
and an anchor $\gamma_Q$ of the end station at the second end such that
$(\gamma_P,\gamma_Q)$ is a transfer pair in $\Reg^\varrho$.
\end{theorem}

This is Proposition~\ref{prop:fx-ends} together with Theorem~\ref{thm:fp-transfer}. With
the chains of Part~VI it gives condition \ref{C2}:

\begin{theorem}[one orbit]\label{thm:fo-main}
Under the hypotheses of Theorem~\textup{\ref{thm:fo-C1}} let $F\in\Sect(O,\bar a)$,
$E\in M_F$ and $\varrho\in\{1,2\}$. Suppose that, for some system of passages which is
admissible for the route $\mathfrak r^\varrho$ \textup{(}Section~\ref{ss:fo-exclusions}\textup{)},
the level $\Lambda_{F,E}$ has no violations along $\mathfrak r^\varrho$. Then
there is an orbit of the Hamiltonian $H+F$ on the level $\Lambda_{F,E}$ which lies in
$\Reg^\varrho$ and passes from $\T^n\times D_1$ to $\T^n\times D_2$. In particular
$(F,E)\in\cT_L$.
\end{theorem}

It is proved in Section~\ref{ss:fp-main}. For a route without fold points this is
Theorem~\ref{thm:dyn-main}.

\subsection{The plan of this part}\label{ss:fo-plan}
Section~\ref{sec:kam} contains the theorems on invariant circles. In
Section~\ref{sec:fold-chart} one chart is constructed over a strip of a fixed width around
a fold point, with an invariant graph and its strong fibres: the \emph{fold chart}. It has
all the properties of the twist charts of Part~VI except the lower bound for the twist.
Near the two ends of the strip it restricts to twist charts which have common anchors with
the stations of the edge, and near the fold point its return map has a normal form with
an error which tends to zero when the sector of the perturbations is narrowed and the
amplitude decreases. In Section~\ref{sec:fold-tuning} this normal form and the theorem of
Section~\ref{sec:kam} give the central circle on the tuned levels, the sign of the twist
on the two sides of it, and the invariant circles which approximate it.
Section~\ref{sec:fold-energy} proves Theorem~\ref{thm:fo-C1}.

The passage occupies Sections~\ref{sec:fold-section}--\ref{sec:fold-passage}.
Section~\ref{sec:fold-section} describes the section of a loop of the strong system near a
fold: the two sides, the labels, the embedding of the part of the section which contains
all the meetings into the cotangent bundle of a torus, the two Lagrangian tori which are
associated with an invariant circle of the fold ring, their periods and their smooth
approximations, and the objects at the two ends of the fold from which the passage starts
and at which it arrives. Section~\ref{sec:barrier} shows that if the anchors at the two
ends do not form a transfer pair, then there is a barrier, with a one-sided prohibition
for the meetings. Section~\ref{sec:two-tori} contains the statement of symplectic topology:
it is derived from the theorem of Dimitroglou Rizell, Goodman and Ivrii that an exact
Lagrangian torus in the cotangent bundle of the two-dimensional torus is Hamiltonian
isotopic to the zero section \cite{DGI16}; this theorem and Birkhoff's theorem on
invariant sets of twist maps, which is used in Section~\ref{sec:barrier}, are the main
external results of this part. The other external results which it uses, such as the
theorems on trigonometric approximation in Section~\ref{sec:kam} and the theorems on
conformal maps and on the extension of smooth functions in Section~\ref{sec:fold-passage},
are listed in Remark~\ref{rem:fp-inputs} and in Section~\ref{ss:fin-structure}. In
Section~\ref{sec:fold-passage} the two are brought to a contradiction, and
Theorem~\ref{thm:fo-main} is proved.

\subsection{The order of the choices}\label{ss:fo-order}
The constructions of this part impose further conditions on the choices of
Theorems~\ref{thm:prep-three} and~\ref{thm:prep-higher}. As in
Section~\ref{ss:dyn-order}, each of them has the admissible form: a parameter of a step is
small, or large, after the objects of the preceding steps. The \emph{design data} are the
objects of the steps \ref{I3}--\ref{IV3} for $n=3$ and \ref{I4}--\ref{V4} for $n\ge4$.
\begin{enumerate}[label=\textup{(O\arabic*)},leftmargin=*,start=6]
\item\label{O6} \emph{Smoothness.} Condition \ref{O1} is strengthened: the order of the real
norms is
\[
 k_0=\max(k_{\mathrm K},k_{\mathrm F})+40 ,
\]
where $k_{\mathrm F}$ is the order of smoothness of Theorem~\ref{thm:km-fold}, and the fold
charts are used with $r=\max(k_{\mathrm K},k_{\mathrm F})+12$
\textup{(}Remark~\ref{rem:fc-O1}\textup{)}. All the statements of Part~VI remain valid
with the larger $k_0$, because they require lower bounds for $k_0$ only.
\item\label{O7} \emph{The neighbourhoods of the folds and the twist bound.} Before the
strengths, that is, after the old part and the routes. The continued arcs of the routes
are covered by finitely many clock charts adapted to the planes of the edges, each of
which is used on a compact part of the arcs in its domain; this finite family is fixed
together with the routes, it contains the clock charts of the node charts and the clock
chart of every fold \textup{(}Section~\ref{ss:fc-setting}\textup{)}, and every station is
taken in a clock chart of this family whose part of the arcs contains the point of the
station. For every fold of the two routes the number $u_f$, and after it a compact
interval\/ $\cI_u$ with $E_*$ in its interior, on which the routes are continued
\textup{(}Proposition~\ref{prop:continuation}\textup{)}, are chosen as in
Section~\ref{ss:fc-ends}, so small that for $E\in\cI_u$ the sets\/ $|J-J_f(E)|\le u_f$ of
the folds of one route are pairwise disjoint and contain neither the nodes, nor for $n=3$
the exceptional points of the arcs, nor the points of the first and of the last station of
the route \textup{(}Section~\ref{ss:nodes-chains}\textup{)}, which lie on the first and on
the last segment, in $D_1$ and in $D_2$, at points which are not fold points. The twist
bound $b_0$ of Section~\ref{ss:edges-stations} is the minimum of the twist
$|\partial_J\Omega|$, computed in each clock chart of the family on its part of the arcs,
over the points of the continued segments of the two routes which lie outside the sets\/
$|J-J_f(E)|<\frac12u_f$ of the folds, and over $E\in\cI_u$; for a route without folds the
minimum is taken over all the points of its continued segments. It is positive: on the
level $E_*$ the twist vanishes on the segments only at their fold points, which are
interior points of the segments \textup{(}the points of a segment are regular points or
fold points, the twist vanishes exactly at the points which are not regular,
Lemma~\ref{lem:edge}, and \ref{R3}\textup{)}; the fold points continue to
unique fold points of the
continued segments \textup{(}Proposition~\ref{prop:continuation}(c)\textup{)}; $\cI_u$ is so
short that the twist does not vanish at the points in question for $E\in\cI_u$
\textup{(}Section~\ref{ss:fc-ends}; for a route without folds this holds for a short
interval by compactness\textup{)}; and a change of the clock multiplies the twist by a
positive factor \textup{(}Lemma~\ref{lem:clock-change}\textup{)}. So $b_0$ is the minimum of
finitely many positive continuous functions on compact sets. Thus $b_0$ is known when the
conditions of \ref{O2} are imposed on the strengths, for the routes with and without
folds. \textup{(}This number is not the number $b_0$ of
\eqref{eq:edge-twist}, which is used near the nodes in Part~V.\textup{)} The later
choices respect these sets: for $n=3$ the radius $\rho_F$ of
Proposition~\ref{prop:three-edges} is smaller than the distance from them to the
exceptional points, and for $n\ge4$ the radius $\rho_{\mathrm n}$ of the step \ref{IV4} is
so small that the balls of radius $3\rho_{\mathrm n}$ around the nodes do not meet them.
\item\label{O8} \emph{The fold strips.} After the design data, for every fold. First the
numbers of Proposition~\ref{prop:fc-chart}, among them the threshold $\xi_{\mathrm f}$; they
depend only on the design data, and not on $H$. Then the
half-width $H$ of the fold strip \textup{(}not to be confused with the integrable
Hamiltonian $H$ of the expression $H+F$\textup{)}: it satisfies $6H\le u_f$, \eqref{eq:fc-H} and the conditions
of Proposition~\ref{prop:fx-passage} on $H$, which involve the loops of the strong systems of
the design part; these conditions are taken with the radius $r_0$ of the sections as it is
decreased in Lemma~\ref{lem:vi-sections}, which depends only on these loops, on the number
$\tau_{\max}$ and on the number $\rho_1$ of the fold, all of them fixed before $H$; for
$n\ge4$ the strip\/ $|J-J_f(E)|\le5H$ lies in the interval of the arc
around the fold point on which the new part was chosen in the step \ref{V4}. Then the
twist bound $b_f$ of \eqref{eq:fc-b0}, the accuracy $\xi^{\mathrm f}_{\mathrm e}$ of the
stations near the fold, the thresholds of Propositions~\ref{prop:fc-ends}
and~\ref{prop:fx-passage} and the number $\epsilon_\flat$ of
\eqref{eq:fx-epsflat} are known.
\item\label{O9} \emph{The corrections.} The size $\xi_{\mathrm c}$ of the part of the final
representative which does not belong to the design part \textup{(}the corrections of the
step \ref{VI3}, respectively the accuracy of the step \ref{VI4}\textup{)} is below the
thresholds of Remark~\ref{rem:fc-order}\,(2). Every condition $\xi_{\mathrm w}\le\xi'$ on the
wide error $\xi_{\mathrm w}=C_{\mathrm w}(\xi_{\mathrm c}+\eta)+\bar C_h\bar d$ of
\eqref{eq:fc-xiw}, with a threshold $\xi'$ which is known at the latest after $H$
\textup{(}the threshold $\xi_{\mathrm f}$ of Proposition~\ref{prop:fc-chart}, which is known
before $H$, and the thresholds of Propositions~\ref{prop:fc-ends} and~\ref{prop:fx-passage}
and of Section~\ref{ss:fx-ends}; the bound \eqref{eq:ft-xiw} follows from $\xi_{\mathrm w}\le\xi_{\mathrm
f}$\textup{)}, is imposed in three parts: $C_{\mathrm w}\xi_{\mathrm c}\le\frac13\xi'$ here,
and $C_{\mathrm w}\eta\le\frac13\xi'$ and $\bar C_h\bar d\le\frac13\xi'$ in the last step
\ref{O11}; the last two parts cannot be imposed here, because the sector and the amplitude
are chosen later. Together with the last step it makes the errors of the edge
charts at the points with\/ $\frac12H\le|J-J_f(E)|\le u_f$ smaller than
$\xi^{\mathrm f}_{\mathrm e}$; these sets contain no nodes and, for $n=3$, no exceptional
points, so the bounds of these errors do not require the strengths to be small
\textup{(}Remark~\ref{rem:fc-order}\,(2)\textup{)}.
\item\label{O10} \emph{The inner widths.} After the final representative: the inner width
$h$ of every fold \textup{(}Section~\ref{ss:fc-setting}\textup{)}, the constants $C_h$,
among them the fixed constant $\bar C_h$ of \eqref{eq:fc-xiw}, $C_t$ and $C_R$ of
Section~\ref{sec:fold-chart}, the sizes $R$, $Z$ of the central zone and the constant $C_z$
of Section~\ref{sec:fold-tuning}, and the thresholds of Theorems~\ref{thm:ft-circle}
and~\ref{thm:ft-ring}, among them the number $\delta_1$ defined after \eqref{eq:ft-eta}.
\textup{(}By Remark~\ref{rem:fc-order}\,(3) the numbers $h$, $C_h$, $\bar C_h$, $C_t$ and
$C_R$ may be fixed already when the spectrum of the final representative is known. The bound
$C_{a_0}=C_{\mathrm w}/\vartheta$ of Section~\ref{sec:fold-chart}, and with it $Z$, is known
earlier: after the design data and, for $n\ge4$, after $\vartheta$.\textup{)}
\item\label{O11} \emph{The last step.} First the sector is so narrow that the deviation
$\eta$ of the perturbation from the final representative is below the thresholds of
Sections~\ref{sec:fold-chart}--\ref{sec:fold-section} which concern it; in particular
$C_{\mathrm w}\eta\le\frac13\xi'$ for the thresholds $\xi'$ of the wide error in \ref{O9},
and $\eta\le\frac12\delta_1$, so that the condition $\delta\le\delta_1$ of
Section~\ref{sec:fold-tuning}, where $\delta=\eta+\bar d+e^{-\mu_Lh/d}$ is the quantity of
\eqref{eq:fc-delta}, can be completed by the amplitude. The interval\/ $\cI$ is a closed
interval with the centre $E_*$ which satisfies \eqref{eq:fe-density}, the conditions of
Remark~\ref{rem:fc-order}\,(4) and of Section~\ref{ss:fe-setting}, and the conditions of
Proposition~\ref{prop:fx-passage} on the length of\/ $\cI$. Finally the amplitude is so
small that all the conditions on $d$, on $d/\vartheta$ and on $\delta$ hold: in particular
$\bar C_h\bar d\le\frac13\xi'$ for the thresholds $\xi'$ of \ref{O9},
$\bar d+e^{-\mu_Lh/d}\le\frac12\delta_1$, \eqref{eq:fe-small}, and the bounds for $d$ of
Propositions~\ref{prop:edges-neighbours} and~\ref{prop:edges-clock} for the twist bound
$b_f$, which are known after $H$ \textup{(}for the twist bound $b_0$ of Part~VI the same
bounds are imposed in the last step as well, see \ref{fin-S4}\textup{)}.
\end{enumerate}
The interval\/ $\cI$ and the bound $\bar a$ are chosen for the whole sector, and not for
the individual perturbations; the sets $M_F$ depend on $F$. The place of the steps
\ref{O6}--\ref{O11} in the chain of the choices is shown in Figure~\ref{fig:order-folds}.

\input{figures/fig-order-folds}

\subsection{The stations near a fold}\label{ss:fo-near}
The twist tends to zero at a fold point, so the stations which lie near a fold cannot have
the twist bound $b_0$, which was fixed before the strengths. They are taken with the
smaller twist bound $b_f$ and with their own accuracy $\xi^{\mathrm f}_{\mathrm e}$
\textup{(}Section~\ref{ss:fc-ends}\textup{)}: a station near the fold is a station at a
point of the arc with\/ $\frac12H\le|J-J_f(E)|\le u_f$ \textup{(}Figure~\ref{fig:fold-widths}\textup{)}. The statements of
Section~\ref{sec:dyn-edges} were proved for an arbitrary twist bound, with thresholds
which depend on it, and each of them concerns one station, two neighbouring stations or
two clock charts at one point. Hence they hold for the stations near a fold, with $b_f$
and $\xi^{\mathrm f}_{\mathrm e}$ in place of $b_0$ and $\xi_{\mathrm e}'$.

\begin{lemma}[stations near a fold]\label{lem:fo-near}
Let the conditions \ref{O1}--\ref{O11} hold and let $E\in\cI$.
\begin{enumerate}[label=\textup{(\alph*)},leftmargin=*]
\item A point of the arc with\/ $\frac12u_f\le|J-J_f(E)|\le u_f$, with its edge chart, a
clock chart, the twist chart of Proposition~\textup{\ref{prop:edges-chart}} and a station
ring, is a station in the sense of
Definition~\textup{\ref{def:edges-station}} and a station near the fold, with the same
twist chart and the same ring, and its anchors in the two senses are the same cycles.
\item Let\/ $\mathfrak e$ be a connected part of the arc which lies on one side of the fold
point in the set\/ $H\le|J-J_f(E)|\le u_f$, and let two stations near the fold with points
in\/ $\mathfrak e$ be given. There are finitely many stations near the fold with points
in\/ $\mathfrak e$, containing the two given ones, and for each of them a passage of
Corollary~\textup{\ref{cor:edges-passage}}, such that if\/ $\Reg$ satisfies the periodic
exclusions and each of these passages satisfies \ref{M1}--\ref{M4}, \ref{K1}, \ref{K2},
then every anchor of the first given station is joined to every anchor of the second one
by a chain in $\Reg$.
\end{enumerate}
\end{lemma}

\begin{proof}
(a) At such a point the twist is at least $b_0$ by \ref{O7} and at least $2b_f$ by
Section~\ref{ss:fc-ends}, and the error of the edge chart is below both accuracies by
\ref{O2} and \ref{O9}; so the point is ordinary in both senses. The twist chart\/
$\mathfrak T(p_b)$ of Proposition~\ref{prop:edges-chart} is obtained from the edge chart
by Proposition~\ref{prop:ring-normal}, and by the last assertion of that proposition the
objects which it constructs, namely the graph, the canonization, the tube and the
fibres, do not depend on the lower bound of the twist, which enters only
the inequality of \ref{T1r}. Hence the twist charts of the point for the two twist bounds
consist of the same objects and differ only in the number\/ $\mathsf t_-$. A ring of this
chart with the properties of
Proposition~\ref{prop:edges-chart}\,(c) for the smaller of the two twist bounds has
these properties for both. Indeed, \eqref{eq:edges-rot} with the smaller bound implies it
with the larger one; the edges of the ring are circles with the properties \textup{(a)},
\textup{(b)} of Theorem~\ref{thm:ring-kam}, in which the twist bound does not occur; and
the gap condition \eqref{eq:ring-gap} with $\delta_g=1$ involves the twist bound only
through the constant $C_\circ$ of Proposition~\ref{prop:ring-classes}, which may be taken
non-increasing in $\mathsf t_-$ for a fixed $\mathsf t_+$: in the proof of that proposition
it is required only that $\frac14\delta_g>4\epsilon_g'$ and
$\frac14\delta_g>(4/\mathsf t_-)\sqrt{\mathsf t_+\epsilon_g'}$, where $\epsilon_g'\le1$, and
this holds if $C_\circ\ge16\max\{1,\sqrt{\mathsf t_+}/\mathsf t_-\}+1$. The two twist
charts have the same upper twist bound, so the gap condition for the smaller lower bound
implies it for the larger one. We take such a ring as the station ring in both senses.
The anchors of a station are the anchors of the interior classes of the rational plateaux
in $[-2,2]$ of its twist chart; so they are the same in the two senses.
(b) By \ref{O9} all the points of\/ $\mathfrak e$ are ordinary with the twist bound $b_f$
and the accuracy $\xi^{\mathrm f}_{\mathrm e}$. This is Theorem~\ref{thm:edges-chain} for
this twist bound.
\end{proof}

\subsection{The exclusions at a fold}\label{ss:fo-exclusions}
For a fold of a route and a level $\Lambda_{F,E}$, $E\in M_F$, a \emph{fold passage} is a
passage of the fold chart through a loop of the strong system in the sense of
Definition~\ref{def:fx-passage}; fold passages exist by
Proposition~\ref{prop:fx-passage}. The exclusion hypotheses for a fold passage are
\ref{M1}--\ref{M4}, \ref{K1}, \ref{K2} for its meeting surface
\textup{(}Section~\ref{ss:fx-meet}\textup{)} and the hypothesis \ref{M5} of
Section~\ref{sec:fold-passage} on the singularities of the two projections of the meeting
surface. A \emph{system of passages} for a route with folds consists of a system of
passages in the sense of Definition~\ref{def:nodes-system} and of one fold passage for
every fold of the route; the level \emph{has no violations} for the system if it has no
violations in the sense of that definition and every fold passage satisfies its
exclusion hypotheses. For every fold we fix two stations in the sets\/
$\frac12u_f\le|J-J_f(E)|\le u_f$ on the two sides of the fold, the \emph{outer stations} of
the fold; the first of them is the one which the route reaches first. Let $k\ge0$ be the
number of the folds of the route, numbered in the order in which the route passes them,
and consider the following $k+1$ pairs of stations: the first station of the route
\textup{(}Section~\ref{ss:nodes-chains}\textup{)} and the first outer station of the first
fold; for $1\le i<k$, the second outer station of the fold $i$ and the first outer station
of the fold $i+1$; and the second outer station of the last fold and the last station of the
route. For $k=0$ this is the single pair of the first and the last station. The part of the
route between the two stations of a pair contains no fold point, and outside the
neighbourhoods of the nodes its twist is at least $b_0$, by \ref{O7}. A system of passages
is \emph{admissible for the route} if it consists of
\begin{enumerate}[label=\textup{(\roman*)},leftmargin=*]
\item for each of these pairs, a system which is admissible for the two stations of the
pair in the sense of Definition~\ref{def:nodes-system};
\item for every fold, and for each of the two parts of the arc between an outer station of
the fold and the end station at the corresponding cut, the passages of
Lemma~\ref{lem:fo-near}\,(b);
\item one fold passage for every fold.
\end{enumerate}
For a route without folds only \textup{(i)} is present, with the first and the last station:
this is the notion of a system which is admissible for the route, for its first and its last
station \textup{(}Definition~\ref{def:nodes-system}\textup{)}, with which
Theorem~\ref{thm:dyn-main} is stated, and Theorem~\ref{thm:fo-main} reduces to that
theorem. The parts \textup{(i)}--\textup{(iii)} of such a system are shown in
Figure~\ref{fig:route-map}.

As in Part~VI, the exclusions are conditions on the level: they concern finitely many
invariant manifolds and their intersections, for objects which are determined by the
perturbation and the energy. It is the task of Part~VIII to show that outside the zero
sets of countably many exclusion charts at least one of the two routes has a system of
passages which is admissible for the route and for which the level has no violations.
}{}
\IfFileExists{sections/40-kam.tex}{\section{Invariant circles of exact maps of finite smoothness}\label{sec:kam}

This section proves Theorem~\ref{thm:ring-kam} and its analogue for the maps with zero mean
twist which appear at the folds. Both follow from one Newton iteration for the
parametrization of an invariant circle with a prescribed Diophantine rotation number. The
iteration is written for an exact area preserving map of an annulus of finite smoothness. Its
linearized equation is reduced to two cohomological equations with constant coefficients by
a frame along the approximate circle, in which the derivative of the map is triangular up to
terms proportional to the error; this is possible because the map preserves area. The
corrections are smoothed by trigonometric truncation, and the convergence in a fixed finite
order is proved by interpolation. The momentum equation needs an auxiliary constant; it
vanishes in the limit because the map is exact. The twist is used only to solve a system of
three or four linear equations for numbers, and at a fold it is replaced by the parameter of
the family. The section does not use the results of Parts~V and~VI.

The orders of smoothness are fixed once and for all.

\begin{center}
\begin{tabular}{lll}
order of the residual in the iteration & $\sigma$ & $10$\\
regular variant: order of the map & $k_1$ & $136$\\
regular variant: order of the circle & & $41$\\
regular variant: order of the Lipschitz dependence & $k_1'$ & $32$\\
order in Theorem~\ref{thm:ring-kam} & $k_{\mathrm K}=k_1+1$ & $137$\\
fold variant: order of the map & $k_{\mathrm F}$ & $1386$\\
fold variant: order of the circle & $k_{\mathrm F}'$ & $541$\\
fold variant: order of the weighted Lipschitz dependence & & $532$
\end{tabular}
\end{center}

\noindent
They come from Proposition~\ref{prop:km-iteration} with $\mu=40$ and $\mu=540$: an
iteration with the parameter $\mu$ needs a map of class $C^{\sigma+5\mu/2+26}$ and gives a
circle of class $C^{\sigma+\mu-9}$; Lemma~\ref{lem:km-stab} loses nine more derivatives in
the Lipschitz estimates. In particular the number $k_{\mathrm K}$ of
Theorem~\ref{thm:ring-kam}, which is used in Section~\ref{ss:dyn-order}, is
\emph{defined} as $k_{\mathrm K}=137$, and $k_{\mathrm F}'=541\ge k_{\mathrm K}+400$.

\subsection{Conventions}\label{ss:km-conv}
For a function $h$ on $\T=\R/\Z$ with values in $\R^q$ and an integer $j\ge0$ we write
\[
 |h|_j=\max_{0\le i\le j}\ \sup_\theta\bigl|h^{(i)}(\theta)\bigr|,
\]
where $|\cdot|$ is the maximum of the absolute values of the components; $|h|_j=\infty$ if
$h$ is not of class $C^j$. For a function $G$ on a set\/ $\Omega\subset\R^q$,
$\|G\|_{C^j(\Omega)}$ is the maximum over the orders $0\le i\le j$ of the suprema of the
partial derivatives. The mean of an integrable function on $\T$ is
$\langle h\rangle=\int_0^1h$, its Fourier coefficients are
$\hat h_\ell=\int_0^1h(\theta)e^{-2\pi i\ell\theta}\,d\theta$, and a \emph{trigonometric
polynomial of degree at most $n$} is a function with $\hat h_\ell=0$ for $|\ell|>n$. For
$\beta\in\R$ we write $h_+=h(\cdot+\beta)$ and $\Delta h=h_+-h$; the number $\beta$ is
always clear from the context.

\begin{definition}\label{def:km-dioph}
For $\gamma>0$ let
\[
 \cD(\gamma)=\Bigl\{\beta\in\R:\ \|\ell\beta\|_{\R/\Z}\ge\frac{\gamma}{\ell^2}\
 \text{for all integers }\ell\ge1\Bigr\}.
\]
\end{definition}

Thus $\cD(1/q)$ is the set $\cD_q$ of Section~\ref{sec:energy}. The set $\cD(\gamma)$ is
closed, invariant under the translations by integers, and contains no rational numbers.

\begin{definition}\label{def:km-exact}
Let\/ $I$ be an interval, let\/ $\Omega$ be the product of\/ $\R\times I$ with a compact box
$\mathsf Z\subset\R^{q'}$ of parameters $z$ \textup{(}possibly $q'=0$\textup{)}, and let
\[
 F_z(x,p)=\bigl(x+\beta+s\,(z_1+A(x,p,z)),\ p+B(x,p,z)\bigr),
\]
where $\beta\in\R$, $s>0$, $z_1$ is either the first component of $z$ or the number zero,
and $A,B$ are functions of class $C^1$ on\/ $\Omega$ of period one in $x$. Then $F_z$ is the
lift of a map of the annulus\/ $\T\times I$ into\/ $\T\times\R$. The family is
\emph{exact} if for every $z\in\mathsf Z$ there is a function $\varphi_z$ of class $C^1$ on\/
$\R\times I$, of period one in $x$, with
\[
 F_z^*(p\,dx)-p\,dx=d\varphi_z ,
\]
and it is \emph{area preserving} if\/ $\det DF_z=1$, the derivative being taken with
respect to $(x,p)$. A map of class $C^1$ of an annulus into\/ $\T\times\R$ which is not of
this form is called exact if it has a lift $f$ with $f(x+1,p)=f(x,p)+(1,0)$ and
$f^*(p\,dx)-p\,dx=d\varphi$ for a function $\varphi$ of class $C^1$ and of period one in
$x$ on the domain of the lift.
\end{definition}

The function $\varphi$ is required to be a function on the annulus itself; this is the
point of the definition. For a closed curve $\Gamma$ in the annulus, of degree one, the
integral of $d\varphi$ over $\Gamma$ vanishes, so $\int_{f(\Gamma)}p\,dx=\int_\Gamma p\,dx$.
A map of class $C^2$ which is exact is area preserving, since $d(f^*(p\,dx))=f^*(dp\wedge
dx)$; for the maps of class $C^1$ which appear below both properties are assumed.

\subsection{Functions on the circle}\label{ss:km-functions}
For an integer $n\ge1$ let $\mathcal F_n$ be the Fej\'er operator,
$\widehat{(\mathcal F_nh)}_\ell=(1-|\ell|/n)_+\hat h_\ell$, and let
$V_n=2\mathcal F_{2n}-\mathcal F_n$ be the operator of de la Vall\'ee Poussin. For a real number $N\ge1$ we put
\[
 \Pi_N=V_{\lceil N\rceil} .
\]

\begin{lemma}[smoothing]\label{lem:km-smooth}
For integers $0\le i\le j$ there is a constant $C_j$ such that for every real $N\ge1$ and
every continuous function $h$ on $\T$:
\begin{enumerate}[label=\textup{(\alph*)},leftmargin=*]
\item $\Pi_Nh$ is a trigonometric polynomial of degree at most $2N+1$; $\Pi_N$ commutes with
the derivative and with the translations, preserves the mean, and $\Pi_Nh=h$ if $h$ is a
trigonometric polynomial of degree at most $N$;
\item $|\Pi_Nh|_j\le3|h|_j$ and\/ $|\Pi_Nh|_j\le C_jN^{j-i}|h|_i$;
\item $|h-\Pi_Nh|_i\le C_jN^{i-j}|h|_j$;
\item if $P$ is a trigonometric polynomial of degree at most $n\ge1$, then
$|P|_j\le(2\pi n)^{j-i}|P|_i$.
\end{enumerate}
\end{lemma}

\begin{proof}
The Fej\'er kernel is positive with integral one, so $\mathcal F_n$ has norm one on continuous
functions and $V_n$ has norm at most three. The multiplier of $V_n$ is
$2(1-|\ell|/(2n))_+-(1-|\ell|/n)_+$; it equals one for $|\ell|\le n$ and vanishes for
$|\ell|\ge2n$. This gives (a) and the first inequality of (b), since $V_n$ commutes with the
derivative. Statement (d) is Bernstein's inequality $|P'|_0\le2\pi n|P|_0$
\textup{(}\cite[Chap.~4]{DeVoreLorentz}\textup{)}, applied $j-i$ times to the
derivatives of $P$; together with (a) and the first inequality it gives the second
inequality of (b), with $C_j=3(2\pi\cdot3)^{j}$. For (c) let $E_n(g)$ be the distance in the
supremum norm from $g$ to the trigonometric polynomials of degree at most $n$. If $P$ is
such a polynomial, then $g-V_ng=(g-P)-V_n(g-P)$, so $|g-V_ng|_0\le4E_n(g)$. By Jackson's
theorem \textup{(}\cite[Chap.~7]{DeVoreLorentz}\textup{)}, $E_n(g)\le C'_rn^{-r}|g^{(r)}|_0$
for $g\in C^r(\T)$. Applying this to $g=h^{(l)}$, $l\le i$, with $r=j-l\ge j-i$, we obtain
(c).
\end{proof}

\begin{lemma}[tame estimates]\label{lem:km-tame}
For integers $j\ge0$, $q\ge1$, $n\ge1$ and a real number $M\ge1$ there is a constant $C$
depending only on $j$, $q$, $n$, $M$, such that the following holds for functions on $\T$.
\begin{enumerate}[label=\textup{(\alph*)},leftmargin=*]
\item \emph{Interpolation.} For $0\le i\le l\le j$:
$|h|_l\le C\,|h|_i^{(j-l)/(j-i)}|h|_j^{(l-i)/(j-i)}$.
\item \emph{Products.} $|f_1\cdots f_n|_j\le C\sum_{a=1}^n|f_a|_j\prod_{b\ne a}|f_b|_0$.
\item \emph{Compositions.} Let\/ $\Omega=\R\times J$, where $J\subset\R^{q-1}$ is a
product of compact intervals, let $G$ be a function of class $C^j$ on\/ $\Omega$ of period
one in the first variable, and let $Y(\theta)=(\theta,0)+\widehat Y(\theta)$ with a map
$\widehat Y:\T\to\R^q$ such that $Y(\R)\subset\Omega$ and $|\widehat Y|_1\le M$. Then
$|G\circ Y|_j\le C\,\|G\|_{C^j(\Omega)}\bigl(1+|\widehat Y|_j\bigr)$.
\item \emph{Differences.} In the situation of \textup{(c)}, let $W:\T\to\R^q$ be such that
$Y+tW\in\Omega$ for $0\le t\le1$ and $|W|_1\le M$. Then
\begin{gather*}
 |G(Y+W)-G(Y)|_j\le C\,\|G\|_{C^{j+1}(\Omega)}\bigl(|W|_j+|W|_0(1+|\widehat Y|_j)\bigr),\\
 |G(Y+W)-G(Y)-DG(Y)W|_j\le C\,\|G\|_{C^{j+2}(\Omega)}\,|W|_0
 \bigl(|W|_j+|W|_0(1+|\widehat Y|_j)\bigr).
\end{gather*}
\end{enumerate}
\end{lemma}

\begin{proof}
(a) It suffices to take $i=0$: the general case follows by applying this case to the
derivatives of order $i$, the derivatives of lower orders being bounded by $|h|_i$. Let
$0<l<j$. Since $|h|_j\ge|h|_0$, the number $N=(|h|_j/|h|_0)^{1/j}$ is at least one (if
$h\ne0$), and by Lemma~\ref{lem:km-smooth}
\[
 |h|_l\le|\Pi_Nh|_l+|h-\Pi_Nh|_l\le C\bigl(N^l|h|_0+N^{l-j}|h|_j\bigr)
 =2C\,|h|_0^{1-l/j}|h|_j^{l/j}.
\]
(b) By Leibniz' rule a derivative of order $l\le j$ of the product is a sum of products
$f_1^{(l_1)}\cdots f_n^{(l_n)}$ with $l_1+\dots+l_n=l$. By (a) with $i=0$,
$|f_a^{(l_a)}|_0\le C|f_a|_0^{1-l_a/j}|f_a|_j^{l_a/j}$, and the product of these bounds is
the weighted geometric mean, with the weights $l_a/j$ and $1-l/j$, of the numbers
$|f_a|_j\prod_{b\ne a}|f_b|_0$ and $\prod_b|f_b|_0$; it is bounded by their sum.

(c) The bound for the supremum is clear. Let $1\le l\le j$. By the formula of Fa\`a di Bruno
the derivative of order $l$ of $G\circ Y$ is a linear combination, with universal
coefficients, of the terms $D^mG(Y)[Y^{(i_1)},\dots,Y^{(i_m)}]$ with $1\le m\le l$,
$i_a\ge1$ and $i_1+\dots+i_m=l$. Here $|Y'|_0\le1+M$, and for $i_a\ge2$, by (a) applied to
$\widehat Y'$ between the orders $0$ and $j-1$,
\[
 |Y^{(i_a)}|_0=|\widehat Y^{(i_a)}|_0\le C\,M^{1-\theta_a}|\widehat Y|_j^{\theta_a},
 \qquad\theta_a=\frac{i_a-1}{j-1}.
\]
The sum of the numbers $\theta_a$ is at most $(l-m)/(j-1)\le1$, so the product of the bounds
is at most $C(1+M)^l(1+|\widehat Y|_j)$.

(d) We write $G(Y+W)-G(Y)=\int_0^1DG(Y+tW)W\,dt$ and
$G(Y+W)-G(Y)-DG(Y)W=\int_0^1(1-t)D^2G(Y+tW)[W,W]\,dt$, and apply (c) to the derivatives
of $G$ along $Y+tW$, whose periodic part is $\widehat Y+tW$, and (b) to the products.
\end{proof}

Below these estimates are used without further reference. We also use that
$|1/f|_j\le C(1+|f|_j)$ if\/ $f\ge\frac12$ and\/ $|f|_1\le M$, which is (c) for the
function $1/y$ on $[\frac12,M+1]$.

\begin{lemma}[cohomological equation]\label{lem:km-cohom}
Let $\gamma>0$ and $\beta\in\cD(\gamma)$.
\begin{enumerate}[label=\textup{(\alph*)},leftmargin=*]
\item For every continuous function $S$ on $\T$ with\/ $\langle S\rangle=0$ there is at
most one continuous function $b$ with\/ $\langle b\rangle=0$ and $\Delta b=S$. If\/
$S\in C^{m+4}(\T)$, $m\ge0$, then it exists, $b\in C^m(\T)$ and
$|b|_m\le\gamma^{-1}|S|_{m+4}$. If $S$ is a trigonometric polynomial of degree at most $n$,
so is $b$. We write $b=\Delta^{-1}S$.
\item Let\/ $\beta'\in\cD(\gamma)$, let $\Delta'$ be the difference operator of\/ $\beta'$,
and let $S\in C^{m+7}(\T)$ with\/ $\langle S\rangle=0$. Then
$|\Delta^{-1}S-\Delta'^{-1}S|_m\le\gamma^{-2}|\beta-\beta'|\,|S|_{m+7}$.
\end{enumerate}
\end{lemma}

\begin{proof}
The equation means $\hat b_\ell(e^{2\pi i\ell\beta}-1)=\hat S_\ell$. Since $\beta$ is
irrational, the coefficients $\hat b_\ell$, $\ell\ne0$, are determined, which gives the
uniqueness and the statement on polynomials. We have
$|e^{2\pi iy}-1|=2|\sin\pi y|\ge4\|y\|_{\R/\Z}$, hence
$|e^{2\pi i\ell\beta}-1|\ge4\gamma/\ell^2$ for $\ell\ne0$. Integrating by parts,
$|\hat S_\ell|\le(2\pi|\ell|)^{-r}|S^{(r)}|_0$. Therefore for $i\le m$
\[
 \sum_{\ell\ne0}(2\pi|\ell|)^i|\hat b_\ell|
 \le\sum_{\ell\ne0}(2\pi|\ell|)^i\,\frac{\ell^2}{4\gamma}\,
 \frac{|S^{(i+4)}|_0}{(2\pi|\ell|)^{i+4}}
 =\frac{|S^{(i+4)}|_0}{64\pi^4\gamma}\sum_{\ell\ne0}\frac1{\ell^2}\le\frac{|S|_{m+4}}{\gamma}.
\]
So the series $\sum\hat b_\ell e^{2\pi i\ell\theta}$ and its derivatives of orders up to
$m$ converge absolutely and uniformly, and (a) follows. For (b),
\[
 \Bigl|\frac1{e^{2\pi i\ell\beta}-1}-\frac1{e^{2\pi i\ell\beta'}-1}\Bigr|
 =\frac{|e^{2\pi i\ell\beta'}-e^{2\pi i\ell\beta}|}
 {|e^{2\pi i\ell\beta}-1|\,|e^{2\pi i\ell\beta'}-1|}
 \le2\pi|\ell|\,|\beta-\beta'|\,\frac{\ell^4}{16\gamma^2},
\]
and the same computation with seven integrations by parts gives the bound, with the
constant $(2\pi)^{-6}\pi^2/(48\gamma^2)<\gamma^{-2}$.
\end{proof}

Thus the inversion of $\Delta$ loses four derivatives, and its Lipschitz dependence on the
frequency, on pairs of points of $\cD(\gamma)$ which may be separated by gaps of the set,
loses seven.

\subsection{The equations of an invariant circle}\label{ss:km-equations}
The iteration is carried out in two settings at once.

\smallskip\noindent
\emph{Setting \textup{(R)} (regular).} Integers $k\ge13$, numbers $\gamma>0$,
$0<c_*\le C_P$, and $\beta\in\cD(\gamma)$ are given. Let $s=1$. Let $P$ be a function of
class $C^{k+1}$ on $[-1,1]$ with $P(0)=0$, $|P'(0)|\ge c_*$ and
$\|P\|_{C^{k+1}}\le C_P$, and let
\[
 F(x,p)=\bigl(x+\beta+A(x,p),\ p+B(x,p)\bigr),\qquad A=P(p)+e_1(x,p),\quad B=e_2(x,p),
\]
where $e_1,e_2$ are functions of class $C^k$ on $\R\times[-1,1]$ of period one in $x$, and
$F$ is exact and area preserving on $\T\times[-1,1]$. There is no parameter $z$. We put
$\epsilon=\|(e_1,e_2)\|_{C^k}$.

\smallskip\noindent
\emph{Setting \textup{(F)} (fold).} Integers $k\ge13$, numbers $\gamma>0$,
$0<c_*\le C_*$, $C_a>0$, $R\ge3$, $Z\ge4$, $s\in(0,1]$ and $\beta\in\cD(\gamma)$ are given.
Let $a$ be a function of class $C^k$ on $\T$ with $\|a\|_{C^k}\le C_a$ and
$\sup|a|\le Z-4$, let $c$ be a number with $c_*\le|c|\le C_*$, and let
\[
 F_z(x,p)=\bigl(x+\beta+s\,(z+A(x,p,z)),\ p+B(x,p,z)\bigr),\qquad
 A=a(x)+\tfrac12c\,p^2+e_1,\quad B=e_2,
\]
where $e_1,e_2$ are functions of class $C^k$ on\/
$\Omega=\R\times[-R,R]\times[-Z,Z]$ of period one in $x$, and the family $F_z$,
$|z|\le Z$, is exact and area preserving. We put $\epsilon=\|(e_1,e_2)\|_{C^k(\Omega)}$.
\textup{(}The number $R$ bounds the momentum; the residual $R(U)$ defined below is always
written with its argument.\textup{)}

\smallskip
In both settings we assume $\epsilon\le1$. The \emph{constants of the data} are the
numbers $k,\gamma,c_*,C_P$ in the setting \textup{(R)}, and $k,\gamma,c_*,C_*,C_a,R,Z$ in
the setting \textup{(F)}; they do not include $s$, $\beta$, the functions, or the numbers
$N$ of the iteration. In this subsection and in Subsections~\ref{ss:km-step}
and~\ref{ss:km-stab}, $C$ denotes positive numbers which depend only on the constants of
the data and on the orders of the norms involved, and the value of $C$ may change from one
occurrence to the next. We have $\|A\|_{C^k},\|B\|_{C^k}\le C$.

The unknowns are $U=(u,v,z,\lambda)$, where $u,v$ are functions on $\T$ and $z,\lambda$
are numbers; in the setting \textup{(R)} the component $z$ is absent. We write
$|U|_j=|u|_j+|v|_j+|z|+|\lambda|$ and
\[
 X(\theta)=\theta+s\,u(\theta),\qquad K=(X,v),\qquad X'=1+s\,u' .
\]
The curve $K:\R\to\R^2$ satisfies $K(\theta+1)=K(\theta)+(1,0)$. The \emph{residual} of
$U$ is
\[
 R(U)=\begin{pmatrix} z+A(K,z)-\Delta u\\ B(K,z)+\lambda-\Delta v\end{pmatrix},
\]
the arguments being taken at $\theta$; in the setting \textup{(R)} the terms with $z$ are
absent. A direct computation gives
\begin{equation}\label{eq:km-residual}
 F_z(K(\theta))-K(\theta+\beta)=\bigl(s\,R_1(U)(\theta),\ R_2(U)(\theta)-\lambda\bigr).
\end{equation}
Hence $R(U)=0$ if and only if $F_z\circ K=K(\cdot+\beta)-(0,\lambda)$; the number
$\lambda$ is the \emph{auxiliary translation} of the momentum. The first row of the
equation $F_z\circ K=K(\cdot+\beta)$ is divided by $s$ in $R(U)$; this is the only
place where $s$ is divided out, and it is done exactly.

Let $A_x,A_p,\dots$ be the partial derivatives of $A,B$, evaluated at $(K,z)$. We put
\begin{gather*}
 D=\begin{pmatrix}1+sA_x&A_p\\ sB_x&1+B_p\end{pmatrix},\qquad
 T=\begin{pmatrix}X'&0\\ s\,v'&1/X'\end{pmatrix},\qquad
 S=\frac{A_p(K,z)}{X'\,X'_+},\\
 c_z=T_+^{-1}\begin{pmatrix}1+A_z\\ B_z\end{pmatrix},\qquad
 c_\lambda=T_+^{-1}\begin{pmatrix}0\\1\end{pmatrix}=\begin{pmatrix}0\\ X'_+\end{pmatrix},
\end{gather*}
and in the setting \textup{(F)} $m(U)=\langle S\rangle$. The matrix $D$ is the derivative
of $F_z$ with respect to $(x,p)$ in the variables $(x/s,p)$:
$D=\Sigma^{-1}DF_z\,\Sigma$ with $\Sigma=\diag(s,1)$; hence $\det D=1$. The derivatives
of the maps $U\mapsto R(U)$ and $U\mapsto S(U)$ in the direction
$\dot U=(\dot u,\dot v,\dot z,\dot\lambda)$ are
\begin{gather}
 DR(U)\dot U=D\begin{pmatrix}\dot u\\ \dot v\end{pmatrix}
 -\begin{pmatrix}\dot u\\ \dot v\end{pmatrix}_+
 +\begin{pmatrix}1+A_z\\ B_z\end{pmatrix}\dot z+\begin{pmatrix}0\\1\end{pmatrix}\dot\lambda,
 \label{eq:km-DR}\\
 \delta S(U)\dot U=\frac{s\,A_{px}\,\dot u+A_{pp}\,\dot v+A_{pz}\,\dot z}{X'X'_+}
 -s\,S\Bigl(\frac{\dot u'}{X'}+\frac{\dot u'_+}{X'_+}\Bigr).\label{eq:km-DS}
\end{gather}
The derivative $\delta S(U)\dot U$ does not depend on $\dot\lambda$, and we write it also
as $\delta S(U)[(\dot u,\dot v),\dot z]$.

For $0<\delta\le\frac14$ let\/ $\cU(\delta)$ be the set of the unknowns $U$ with $u,v$ of
class $C^{11}$ such that
\begin{itemize}
\item in the setting \textup{(R)}: $|u|_{11}+|v|_{11}\le\delta$;
\item in the setting \textup{(F)}: $|u|_{11}\le C_0+4\delta$ and\/
$|v|_{11}+|z+\langle a\rangle|\le\delta$, where $C_0=6\gamma^{-1}C_a$.
\end{itemize}
In the setting \textup{(F)} we always assume $s\,(C_0+2)\le\frac14$. Then for
$U\in\cU(\frac14)$ we have $|u|_{11}\le C_0+1$ in the setting \textup{(F)},
$\frac34\le X'\le\frac54$, $|v|\le\frac14$ and $|z|\le Z-3$, so $(K,z)$ lies in the
domain of $A,B$ with a margin.

\begin{lemma}[the frame]\label{lem:km-frame}
Let $U\in\cU(\frac14)$.
\begin{enumerate}[label=\textup{(\alph*)},leftmargin=*]
\item For every $j\ge0$ the functions $T,T^{-1},c_\lambda$ have $C^j$ norms at most
$C(1+|U|_{j+1})$; for $0\le j\le k-1$ the same holds for $D,S,c_z$; and\/
$|R(U)|_j\le C(1+|U|_j)$ for $j\le k$. The functions $T$, $T^{-1}$, $c_\lambda$, $D$, $S$,
$c_z$ do not depend on the number $\lambda$, which may therefore be omitted from the norm
of\/ $U$ in their bounds.
\item If\/ $u,v$ are of class $C^2$, then
\[
 T_+^{-1}DT=\begin{pmatrix}1+\zeta_1&S\\ \zeta_2&1+\zeta_3\end{pmatrix},\qquad
 \begin{pmatrix}\zeta_1\\ \zeta_2\end{pmatrix}=s\,T_+^{-1}R(U)' ,
\]
and if\/ $|\zeta_1|<1$, then $\zeta_3=(S\zeta_2-\zeta_1)/(1+\zeta_1)$. \textup{(}The
letters $e_1,e_2$ are reserved for the perturbations in the settings \textup{(R)},
\textup{(F)}.\textup{)}
\item Let $\vartheta=s+\delta+\epsilon$ in the setting \textup{(F)} and
$\vartheta=\delta+\epsilon$ in the setting \textup{(R)}, and let $U\in\cU(\delta)$. In the
setting \textup{(F)}
\[
 |X'-1|_9+|c_{\lambda,2}-1|_9\le Cs,\quad |c_{z,1}-1|_9+|c_{z,2}|_9+|S|_9\le C\vartheta,
 \quad |A_{pp}-c|_9+|A_{px}|_9+|A_{pz}|_9\le C\epsilon ;
\]
in the setting \textup{(R)}
$|X'-1|_9+|c_{\lambda,2}-1|_9\le2\delta$, $|S|_9\le C$ and\/
$|S-P'(0)|_0\le C\vartheta$.
\end{enumerate}
\end{lemma}

\begin{proof}
(a) The entries of $T$, $T^{-1}$, $c_\lambda$ are $X'$, $1/X'$, $s\,v'$ and their
translates. The other entries are products of the derivatives of $A$ and $B$ of orders at
most two along
$Y=(X,v,z)$, of $u',v'$ and of the functions $1/X'$, $1/X'_+$; the periodic part of $Y$ is
$(su,v,z)$, whose $C^1$ norm is at most $C_0+2+Z$. Lemma~\ref{lem:km-tame} gives the
bounds; for $R(U)$ we use in addition $|\Delta u|_j\le2|u|_j$.

(b) Let $\tau=(X',s\,v')^t$ be the first column of $T$. Differentiating $R(U)$ we get
$R(U)'=\bigl(A_xX'+A_pv'-\Delta u',\ B_xX'+B_pv'-\Delta v'\bigr)^t$, and a direct
computation, in which $s\,A_x(1/s+u')=A_xX'$, gives $D\tau=\tau_++s\,R(U)'$. Since
$T_+^{-1}\tau_+=(1,0)^t$, the first column of $T_+^{-1}DT$ is
$(1,0)^t+s\,T_+^{-1}R(U)'$. The second column is
$T_+^{-1}D(0,1/X')^t$, whose first component is $A_p/(X'X'_+)=S$, because
$T_+^{-1}=\bigl(\begin{smallmatrix}1/X'_+&0\\-s\,v'_+&X'_+\end{smallmatrix}\bigr)$.
Finally $\det T=\det T_+=\det D=1$, so $(1+\zeta_1)(1+\zeta_3)-S\zeta_2=1$.

(c) In the setting \textup{(F)}, $X'-1=s\,u'$, $c_{\lambda,2}-1=X'_+-1$,
$c_{z,1}=(1+A_z)/X'_+$, $c_{z,2}=-s\,v'_+(1+A_z)+X'_+B_z$ and
$S=(c\,v+\partial_pe_1)/(X'X'_+)$, while $A_z=\partial_ze_1$, $B_z=\partial_ze_2$,
$A_{pp}-c=\partial_p^2e_1$, $A_{px}=\partial_x\partial_pe_1$, $A_{pz}=\partial_z\partial_pe_1$
are evaluated along $Y$; the bounds follow from Lemma~\ref{lem:km-tame} and
$|u|_{11}\le C_0+1$, $|v|_{11}\le\delta$. In the setting \textup{(R)} $X'-1=u'$ and
$A_p=P'(v)+\partial_pe_1$, so
$|S-P'(0)|_0\le|P'(v)-P'(0)|_0+\epsilon+C_P|1/(X'X'_+)-1|_0\le C(\delta+\epsilon)$.
\end{proof}

The coefficient $S$ is the twist of the map across the circle, as the next lemma shows.

\begin{lemma}[coordinates along a circle]\label{lem:km-coord}
Let $U\in\cU(\frac14)$ with $u,v$ of class $C^3$, $R(U)=0$ and $\lambda=0$, and let
$r_0=1$ in the setting \textup{(F)} and $r_0=\frac12$ in the setting \textup{(R)}. The map
$\Psi(\theta,r)=\bigl(X(\theta),\ v(\theta)+r/X'(\theta)\bigr)$ is a diffeomorphism of\/
$\R^2$ which commutes with the translation by $(1,0)$ and satisfies
$\Psi^*(dp\wedge dx)=dr\wedge d\theta$. For $|r|\le r_0$ the map
$G=\Psi^{-1}\circ F_z\circ\Psi$ is defined, $G(\theta,0)=(\theta+\beta,0)$,
\[
 DG(\theta,0)=\begin{pmatrix}1&s\,S(\theta)\\0&1\end{pmatrix},
\]
and
\[
 G(\theta,r)=\Bigl(\theta+\beta+s\bigl(S(\theta)\,r+r^2\,\Theta(\theta,r)\bigr),\
 r+r^2\,\Theta_2(\theta,r)\Bigr),
\]
where $\Theta,\Theta_2$ are continuous and bounded by a constant which depends only on the
constants of the data and on an upper bound for $|U|_3$; in particular it does not depend
on $s$.
\end{lemma}

\begin{proof}
The map $X$ is a diffeomorphism of $\R$ with $X(\theta+1)=X(\theta)+1$, and for fixed
$\theta$ the second component of $\Psi$ is an affine bijection in $r$; hence $\Psi$ is a
diffeomorphism. Its Jacobian matrix is
$\bigl(\begin{smallmatrix}X'&0\\ v'-rX''/X'^2&1/X'\end{smallmatrix}\bigr)$, of
determinant one. For $|r|\le r_0$ the point $\Psi(\theta,r)$ satisfies
$|p|\le\frac14+\frac43r_0$, so it lies in the domain of $F_z$. Since $R(U)=0$ and
$\lambda=0$, \eqref{eq:km-residual} gives $F_z\circ K=K_+$, that is,
$G(\theta,0)=(\theta+\beta,0)$. The derivative of $\Psi$ at $(\theta,0)$ is
$\Sigma T\Sigma^{-1}$ and $DF_z=\Sigma D\Sigma^{-1}$, with $\Sigma=\diag(s,1)$, so by
Lemma~\ref{lem:km-frame}(b) with $R(U)=0$
\[
 DG(\theta,0)=\Sigma\,T_+^{-1}DT\,\Sigma^{-1}
 =\Sigma\begin{pmatrix}1&S\\0&1\end{pmatrix}\Sigma^{-1}
 =\begin{pmatrix}1&sS\\0&1\end{pmatrix}.
\]
For the first component, $R_1(U)=0$ gives
$X(\theta)+\beta+s(z+A(K(\theta),z))=X(\theta+\beta)$, hence
\[
 G_1(\theta,r)-\theta-\beta=X^{-1}\bigl(X(\theta+\beta)+s\Upsilon\bigr)
 -X^{-1}\bigl(X(\theta+\beta)\bigr)=s\,\Upsilon\int_0^1(X^{-1})'\bigl(X(\theta+\beta)
 +ts\Upsilon\bigr)\,dt ,
\]
where $\Upsilon(\theta,r)=A(\Psi(\theta,r),z)-A(K(\theta),z)$. The last integral times
$\Upsilon$ is a function $\Theta_1$ of class $C^2$ in $r$ with $\Theta_1(\theta,0)=0$,
$\partial_r\Theta_1(\theta,0)=A_p(K,z)/(X'X'_+)=S$, and with second derivative in $r$
bounded in terms of $\|A\|_{C^2}$, of $1/X'\le\frac43$, of
$|(X^{-1})''|\le C\,s\,|u|_2$ and of $|(X^{-1})'''|\le C\,s\,(|u|_3+|u|_2^2)$; the last
bound enters through the term $(X^{-1})'''\,(t\,s\,\partial_r\Upsilon)^2$ of the second
derivative of the integrand. Taylor's formula gives $\Theta$. The second component
$G_2$ vanishes for $r=0$, its derivative in $r$ at $r=0$ is one, and its second derivative
in $r$ is bounded in terms of $\|B\|_{C^2}$, $\|A\|_{C^2}$ and $|U|_3$; Taylor's formula
gives $\Theta_2$.
\end{proof}

Thus in the area preserving coordinates $(\theta,r)$ along an invariant circle the
linearized angular displacement across the circle is $s\,S(\theta)\,r$.

\begin{lemma}[the auxiliary translation]\label{lem:km-lambda}
Let $U=(u,v,z,\lambda)$ with $u,v$ of class $C^1$, $X'>0$, $(K,z)$ in the domain of\/
$A,B$, and $R(U)=0$. Then $\lambda=0$.
\end{lemma}

\begin{proof}
By \eqref{eq:km-residual}, $F_z(K(\theta))=(X(\theta+\beta),v(\theta+\beta)-\lambda)$.
Hence
\[
 \int_0^1(F_z\circ K)^*(p\,dx)=\int_0^1\bigl(v(\theta+\beta)-\lambda\bigr)X'(\theta+\beta)\,
 d\theta=\int_0^1K^*(p\,dx)-\lambda ,
\]
since $\int_0^1X'=X(1)-X(0)=1$. By exactness, $(F_z\circ K)^*(p\,dx)-K^*(p\,dx)
=d(\varphi_z\circ K)$, and $\varphi_z(K(1))=\varphi_z(K(0)+(1,0))=\varphi_z(K(0))$. So
$\lambda=0$.
\end{proof}

No exactness of approximate solutions is needed for this conclusion.

\subsection{The linear system for the numbers}\label{ss:km-mean}
A \emph{pair of inversions} consists of two operators $\mathcal J_1,\mathcal J_2$ on
continuous functions, each of which is either $h\mapsto\Delta^{-1}(h-\langle h\rangle)$
(defined on $C^4(\T)$) or $h\mapsto\Delta^{-1}\Pi_{N'}(h-\langle h\rangle)$ for some real
$N'\ge1$. By Lemmas~\ref{lem:km-smooth} and~\ref{lem:km-cohom},
\begin{equation}\label{eq:km-J}
 |\mathcal Jh|_j\le6\gamma^{-1}|h|_{j+4},\qquad\langle\mathcal Jh\rangle=0,\qquad
 \mathcal J(\text{constant})=0 .
\end{equation}
Let $U\in\cU(\delta)$, let $g=(g_1,g_2)$ be a function of class $C^9$ on $\T$, and in
the setting \textup{(F)} let $m_g$ be a number. For numbers
$\dot\lambda,\dot z,l,l_1$ \textup{(}$\dot z=0$ in the setting \textup{(R)}\textup{)} put
\begin{equation}\label{eq:km-xi}
 b=g+c_z\dot z+c_\lambda\dot\lambda,\qquad \xi_2=l+\mathcal J_2b_2,\qquad
 \xi_1=l_1+\mathcal J_1(b_1+S\xi_2),
\end{equation}
and consider the equations
\begin{equation}\label{eq:km-numbers}
 \langle b_2\rangle=0,\quad \langle b_1+S\xi_2\rangle=0,\quad \langle X'\xi_1\rangle=0,
 \quad \bigl\langle\delta S(U)[T\xi,\dot z]\bigr\rangle=-m_g ,
\end{equation}
the last one in the setting \textup{(F)} only.

\begin{lemma}[the numbers]\label{lem:km-mean}
There are $\delta_*\in(0,\frac14]$, $s_*>0$, $\epsilon_*>0$ and $C$, depending only on
the constants of the data, with the following property. Let $\delta\le\delta_*$,
$\epsilon\le\epsilon_*$, in the setting \textup{(F)} $s\le s_*$, and let $U\in\cU(\delta)$.
Then for every pair of inversions and all $g$, $m_g$ the system \eqref{eq:km-numbers} has a
unique solution $(\dot\lambda,\dot z,l,l_1)$, and
$|\dot\lambda|+|\dot z|+|l|+|l_1|\le C\,(|g|_9+|m_g|)$.
\end{lemma}

\begin{proof}
By \eqref{eq:km-xi}, $\xi=\xi^g+\dot\lambda\,\xi^\lambda+\dot z\,\xi^z+l\,\xi^l
+l_1\,\xi^{l_1}$, where
\begin{gather*}
 \xi^g=\bigl(\mathcal J_1(g_1+S\mathcal J_2g_2),\ \mathcal J_2g_2\bigr),\qquad
 \xi^\lambda=\bigl(\mathcal J_1(S\mathcal J_2(c_{\lambda,2}-1)),\
 \mathcal J_2(c_{\lambda,2}-1)\bigr),\\
 \xi^z=\bigl(\mathcal J_1(c_{z,1}+S\mathcal J_2c_{z,2}),\ \mathcal J_2c_{z,2}\bigr),\qquad
 \xi^l=(\mathcal J_1S,\ 1),\qquad \xi^{l_1}=(1,\ 0);
\end{gather*}
here we used $\mathcal J_2c_{\lambda,2}=\mathcal J_2(c_{\lambda,2}-1)$. By
\eqref{eq:km-J} and Lemma~\ref{lem:km-frame}, $|\xi^g|_1\le C|g|_9$, $|\xi^z|_1\le C$,
$|\xi^l|_1\le C$, and in the setting \textup{(F)} $|\xi^\lambda|_1\le Cs$,
$|\xi^z_2|_1\le C\vartheta$, $|\xi^l_1|_1\le C\vartheta$, while in the setting
\textup{(R)} $|\xi^\lambda|_1\le C\delta$. Since the functions $\mathcal Jh$ have mean
zero and $\langle X'\rangle=1$, the first three equations read
\begin{gather*}
 \dot\lambda+\langle c_{z,2}\rangle\,\dot z=-\langle g_2\rangle,\\
 \langle S\xi^\lambda_2\rangle\,\dot\lambda
 +\bigl(\langle c_{z,1}\rangle+\langle S\xi^z_2\rangle\bigr)\dot z+\langle S\rangle\,l
 =-\langle g_1+S\xi^g_2\rangle,\\
 l_1+\langle(X'-1)\xi^\lambda_1\rangle\,\dot\lambda+\langle(X'-1)\xi^z_1\rangle\,\dot z
 +\langle(X'-1)\xi^l_1\rangle\,l=-\langle(X'-1)\xi^g_1\rangle .
\end{gather*}
In the setting \textup{(F)} we write the left side of the last equation of
\eqref{eq:km-numbers} using \eqref{eq:km-DS} with $(\dot u,\dot v)=T\xi
=(X'\xi_1,\ s\,v'\xi_1+\xi_2/X')$:
$\delta S(U)[T\xi,\dot z]=c\,\xi_2+\Upsilon$, where
\begin{multline*}
 \Upsilon=\Bigl(\frac{A_{pp}}{X'^2X'_+}-c\Bigr)\xi_2+\frac{A_{pp}\,s\,v'\xi_1}{X'X'_+}
 +\frac{s\,A_{px}X'\xi_1+A_{pz}\dot z}{X'X'_+}\\
 -sS\Bigl(\frac{(X'\xi_1)'}{X'}+\frac{(X'\xi_1)'_+}{X'_+}\Bigr).
\end{multline*}
By Lemma~\ref{lem:km-frame}(c), $|\Upsilon|_0\le C\vartheta(|\xi|_1+|\dot z|)$, and
$\langle\xi_2\rangle=l$. So the last equation reads
$c\,l+\langle\Upsilon\rangle=-m_g$, where $\langle\Upsilon\rangle$ is a linear function of
the four numbers with coefficients bounded by $C\vartheta$, plus a term bounded by
$C\vartheta|g|_9$.

In the setting \textup{(F)}, with the unknowns ordered as $(\dot\lambda,\dot z,l,l_1)$ and
the equations as the first, the second, the last and the third, the matrix of the system
differs from $\diag(1,1,c,1)$ by at most $C\vartheta$ in every entry, by the bounds above
and Lemma~\ref{lem:km-frame}(c). In the setting \textup{(R)}, with the unknowns
$(\dot\lambda,l,l_1)$, it differs from $\diag(1,P'(0),1)$ by at most $C\vartheta$, since
$|X'-1|_0\le\delta$ and $|\langle S\rangle-P'(0)|\le C\vartheta$. The inverses of the model
matrices have norms at most $1+1/c_*$. If $\delta_*$, $\epsilon_*$ and $s_*$ are so small
that $C\vartheta\le1/(8(1+1/c_*))$, the matrix is invertible with an inverse of norm at
most $2(1+1/c_*)$. The right sides are bounded by $C(|g|_9+|m_g|)$.
\end{proof}

The twist enters only through $\langle S\rangle$ in the setting \textup{(R)}; in the
setting \textup{(F)} the coefficient $\langle S\rangle$ is small and plays no role, and the
nondegeneracy comes from the coefficient one of $\dot z$ and from $c$.

\subsection{One step of the iteration}\label{ss:km-step}
Let $\sigma=10$ and $\bar k=k-\sigma$, and assume $\bar k\ge16$. The size of an unknown is measured
by
\[
 \mathsf E(U)=|R(U)|_\sigma\quad\text{(R)},\qquad
 \mathsf E(U)=|R(U)|_\sigma+|m(U)|\quad\text{(F)},\qquad \mathsf H(U)=1+|U|_k .
\]
Let $\delta_*,s_*,\epsilon_*$ be the numbers of Lemma~\ref{lem:km-mean}; from now on
$\epsilon\le\epsilon_*$, and in the setting \textup{(F)} $s\le s_*$ and
$s\,(C_0+2)\le\frac14$.

\begin{definition}\label{def:km-step}
Let $U\in\cU(\delta_*)$ with $u,v$ of class $C^\infty$, and let $1\le N\le M$. The
\emph{Newton step} with the parameters $N,M$ is the unknown $U'=U+\dot U$ defined as
follows. Let $\mathcal J_2h=\Delta^{-1}\Pi_N(h-\langle h\rangle)$,
$\mathcal J_1h=\Delta^{-1}\Pi_{6N}(h-\langle h\rangle)$, $g=T_+^{-1}R(U)$, and in the
setting \textup{(F)} $m_g=m(U)$. Let $(\dot\lambda,\dot z,l,l_1)$ be the solution of
\eqref{eq:km-numbers} given by Lemma~\ref{lem:km-mean}, let $\xi$ be defined by
\eqref{eq:km-xi}, $\hat w=T\xi=(X'\xi_1,\ s\,v'\xi_1+\xi_2/X')$, and
\[
 \dot U=\bigl(\Pi_M\hat w_1,\ \Pi_M\hat w_2,\ \dot z,\ \dot\lambda\bigr).
\]
\end{definition}

\begin{lemma}[one step]\label{lem:km-step}
Let $C_3\ge1$. There are $\epsilon_2>0$ and $C_6$, depending only on the constants of the
data and on $C_3$, with the following property. Let $U\in\cU(\frac12\delta_*)$ with $u,v$
of class $C^\infty$, let $1\le N\le M$, and assume
\[
 E:=\mathsf E(U)\le\epsilon_2N^{-9},\qquad |U|_{\sigma+2}\le C_3N,\qquad
 H:=\mathsf H(U)\le N^{\bar k-1},\qquad |U|_{k+1}\le C_3N^5H .
\]
Then the Newton step $U'=U+\dot U$ with the parameters $N,M$ is defined and:
\begin{enumerate}[label=\textup{(\alph*)},leftmargin=*]
\item $\dot u,\dot v$ are trigonometric polynomials of degree at most $2M+1$, and
$\langle\dot u\rangle=0$;
\item $|\dot U|_\sigma\le C_6N^8E$, $|\dot U|_{\sigma+1}\le C_6N^9E$ and
$|\dot U|_k\le C_6(N^{\bar k+8}+N^9H)E$;
\item $U+t\dot U\in\cU(\delta_*)$ for $0\le t\le1$, and
\[
 \mathsf E(U')\le C_6\Bigl(N^{16}E^2+N^{1-\bar k}H+\Bigl(\frac NM\Bigr)^{\bar k}N^8E
 +M^{-\bar k}N^9HE\Bigr).
\]
\end{enumerate}
\end{lemma}

\begin{proof}
In this proof $C$ depends on the constants of the data and on $C_3$. Since
$U\in\cU(\frac12\delta_*)$, the $C^\sigma$ norms of $T,T^{-1},S,D,c_z,c_\lambda$ are at most
$C$ by Lemma~\ref{lem:km-frame}(a).

\emph{The functions $\xi$.} We have $|g|_\sigma\le C|R(U)|_\sigma\le CE$, so by
Lemma~\ref{lem:km-mean} the four numbers are bounded by $CE$, and $|b|_\sigma\le CE$. For
$\mathcal J=\mathcal J_1,\mathcal J_2$ and $j\ge0$, Lemmas~\ref{lem:km-cohom}
and~\ref{lem:km-smooth} give
\[
 |\mathcal Jh|_j\le C\,N^{(j+4-\sigma)_+}|h|_\sigma :
\]
for $j+4\le\sigma$ this is \eqref{eq:km-J}, and for $j+4>\sigma$ we use
$|\Pi_{N'}h|_{j+4}\le CN'^{j+4-\sigma}|h|_\sigma$ with $N'=N$ or $6N$. Hence
$|\xi_2|_j\le CN^{(j+4-\sigma)_+}E$, then $|b_1+S\xi_2|_\sigma\le CN^4E$, and
\begin{equation}\label{eq:km-xi-bound}
 |\xi|_j\le C\,N^{(j+4-\sigma)_++4}E\qquad(j\ge0).
\end{equation}
In particular $|\xi|_0\le CN^4E$, $|\xi|_\sigma\le CN^8E$, $|\xi|_{\sigma+1}\le CN^9E$ and
$|\xi|_k\le CN^{\bar k+8}E$. Moreover $\xi_2$ is a trigonometric polynomial of degree at most
$2N+1$.

\emph{The corrections.} By Lemma~\ref{lem:km-tame}(b) and Lemma~\ref{lem:km-frame}(a),
$|\hat w|_j\le C(|\xi|_j+(1+|U|_{j+1})|\xi|_0)$. With $|U|_{\sigma+1}\le C$,
$|U|_{\sigma+2}\le C_3N$, $|U|_{k+1}\le C_3N^5H$ and \eqref{eq:km-xi-bound} this gives
$|\hat w|_\sigma\le CN^8E$, $|\hat w|_{\sigma+1}\le CN^9E$ and
$|\hat w|_k\le C(N^{\bar k+8}+N^9H)E$. Since $|\Pi_M h|_j\le3|h|_j$, (b) follows, and (a)
follows from Lemma~\ref{lem:km-smooth}(a) and from
$\langle\Pi_M\hat w_1\rangle=\langle X'\xi_1\rangle=0$. If $\epsilon_2$ is small, then
$|\dot U|_{11}\le C\epsilon_2\le\frac12\delta_*$, which gives the first assertion of (c),
and $|R(U)|_1\le E$ is so small that $|\zeta_1|\le\frac12$ in Lemma~\ref{lem:km-frame}(b).

\emph{An identity for the new residual.} Let $N_S=\bigl(\begin{smallmatrix}1&S\\0&1
\end{smallmatrix}\bigr)$, $\mathcal E=\bigl(\begin{smallmatrix}\zeta_1&0\\\zeta_2&\zeta_3
\end{smallmatrix}\bigr)$, so that $T_+^{-1}DT=N_S+\mathcal E$. By \eqref{eq:km-xi} and the
first two equations of \eqref{eq:km-numbers},
\[
 \Delta\xi_2=\Pi_N b_2=b_2-r_2,\qquad \Delta\xi_1=\Pi_{6N}(b_1+S\xi_2)=b_1+S\xi_2-r_1,
\]
where $r_2=(1-\Pi_N)b_2$ and $r_1=(1-\Pi_{6N})(b_1+S\xi_2)$. Thus
$\xi_+-N_S\xi=b-r$. By \eqref{eq:km-DR},
\[
 DR(U)(\hat w,\dot z,\dot\lambda)=T_+\bigl((N_S+\mathcal E)\xi-\xi_++c_z\dot z
 +c_\lambda\dot\lambda\bigr)=T_+(\mathcal E\xi+r)-T_+g=T_+(\mathcal E\xi+r)-R(U).
\]
Let $w=\hat w-\Pi_M\hat w$ and $Q=R(U')-R(U)-DR(U)\dot U$. Since
$DR(U)\dot U=DR(U)(\hat w,\dot z,\dot\lambda)-(Dw-w_+)$,
\begin{equation}\label{eq:km-newR}
 R(U')=T_+(\mathcal E\xi+r)-(Dw-w_+)+Q .
\end{equation}

\emph{The estimates.} (i) By Lemma~\ref{lem:km-frame}(b), $|\mathcal E|_\sigma\le
C|R(U)|_{\sigma+1}$, and by Lemma~\ref{lem:km-smooth} and Lemma~\ref{lem:km-frame}(a)
\begin{multline*}
 |R(U)|_{\sigma+1}\le|\Pi_NR(U)|_{\sigma+1}+|(1-\Pi_N)R(U)|_{\sigma+1}\\
 \le C\bigl(NE+N^{\sigma+1-k}|R(U)|_k\bigr)\le C\bigl(NE+N^{1-\bar k}H\bigr)\le C .
\end{multline*}
Hence, since $N^8E\le1$,
$|T_+\mathcal E\xi|_\sigma\le C(NE+N^{1-\bar k}H)N^8E\le C(N^9E^2+N^{1-\bar k}H)$.

(ii) We have $|(1-\Pi_{N'})h|_\sigma\le CN'^{\sigma-k+1}|h|_{k-1}$ and, by
Lemma~\ref{lem:km-frame}(a),
\[
 |g|_{k-1}\le C\bigl(|T^{-1}|_0|R(U)|_{k-1}+|T^{-1}|_{k-1}|R(U)|_0\bigr)\le CH,\qquad
 |c_z\dot z+c_\lambda\dot\lambda|_{k-1}\le CHE,
\]
so $|b|_{k-1}\le CH$ and $|r_2|_\sigma+|(1-\Pi_{6N})b_1|_\sigma\le CN^{1-\bar k}H$. The
product of the trigonometric polynomials $\Pi_NS$ and $\xi_2$ has degree at most $4N+2\le
6N$, so it is reproduced by $\Pi_{6N}$, and
\[
 |(1-\Pi_{6N})(S\xi_2)|_\sigma=|(1-\Pi_{6N})\bigl(((1-\Pi_N)S)\,\xi_2\bigr)|_\sigma
 \le C\,N^{\sigma+1-k}|S|_{k-1}\,|\xi_2|_\sigma\le CN^{1-\bar k}H .
\]
Here the inequality is obtained as follows: $|(1-\Pi_{6N})\varphi|_\sigma\le4|\varphi|_\sigma$
for every $\varphi$, since the norm of\/ $\Pi_{6N}$ is at most $3$; by
Lemma~\ref{lem:km-tame} the norm $|\varphi\,\xi_2|_\sigma$ of a product is at most
$C(|\varphi|_\sigma|\xi_2|_0+|\varphi|_0|\xi_2|_\sigma)$; and
$|(1-\Pi_N)S|_\sigma\le CN^{\sigma+1-k}|S|_{k-1}$ by Lemma~\ref{lem:km-smooth}. The smoothing
estimate is thus applied to $S$, and not to the product.
So $|T_+r|_\sigma\le CN^{1-\bar k}H$.

(iii) $|Dw-w_+|_\sigma\le C|w|_\sigma\le CM^{\sigma-k}|\hat w|_k
\le CM^{-\bar k}(N^{\bar k+8}+N^9H)E$.

(iv) The components of $Q$ are $A(K',z')-A(K,z)-DA(K,z)W$ and the same for $B$, where
$K'$, $z'$ belong to $U'$ and $W=(s\dot u,\dot v,\dot z)$; the terms of $R$ which are
linear in $U$ cancel. By Lemma~\ref{lem:km-tame}(d) with $j=\sigma$,
$|Q|_\sigma\le C|\dot U|_\sigma^2\le CN^{16}E^2$.

(v) In the setting \textup{(F)}, $S(U)$ is at every $\theta$ a function of class $C^2$ of
$(s u,s u',s u'_+,v,z)$, namely $A_p(\theta+su,v,z)/((1+su')(1+su'_+))$; by Taylor's
formula $m(U')=m(U)+\langle\delta S(U)\dot U\rangle+Q_S$ with $|Q_S|\le C|\dot U|_1^2\le
CN^{16}E^2$. By the last equation of \eqref{eq:km-numbers},
$\langle\delta S(U)[\hat w,\dot z]\rangle=-m(U)$, so
$m(U')=-\langle\delta S(U)[w,0]\rangle+Q_S$, and $|\delta S(U)[w,0]|_0\le C|w|_1$ is
bounded as in (iii).

Adding (i)--(v) and using \eqref{eq:km-newR} we obtain (c).
\end{proof}

\subsection{The iteration}\label{ss:km-iteration}

\begin{proposition}[the iteration]\label{prop:km-iteration}
Let $\mu\ge40$ be an even integer, $k=\sigma+\frac52\mu+26$ and $k'=\sigma+\mu-9$, and
consider the setting \textup{(R)} or \textup{(F)} with this $k$. Let
$U^{\mathrm{mod}}=0$ in the setting \textup{(R)} and
$U^{\mathrm{mod}}=\bigl(\Delta^{-1}(a-\langle a\rangle),0,-\langle a\rangle,0\bigr)$ in the
setting \textup{(F)}. For every $\eta>0$ there are $\epsilon_0>0$ and, in the setting
\textup{(F)}, $s_0>0$, depending only on the constants of the data, on $\mu$ and on $\eta$,
such that if\/ $\epsilon\le\epsilon_0$ \textup{(}and $s\le s_0$\textup{)} there is an
unknown $U_\infty=(u,v,z,\lambda)$ with $u,v$ of class $C^{k'}$ and
\[
 R(U_\infty)=0,\quad \lambda=0,\quad \langle u\rangle=0,\quad
 U_\infty\in\cU(\tfrac12\delta_*),\quad |U_\infty-U^{\mathrm{mod}}|_{k'}\le\eta ,
\]
and in the setting \textup{(F)} moreover $m(U_\infty)=0$.
\end{proposition}

\begin{proof}
\emph{The starting point.} In the setting \textup{(R)} let $U_0=0$. In the setting
\textup{(F)} let $U_0=(u_0,0,-\langle a\rangle,0)$ with
$u_0=\Delta^{-1}\Pi_{N_0}(a-\langle a\rangle)$, where $N_0\ge1$ will be chosen below; $u_0$
is a trigonometric polynomial with mean zero. By Lemmas~\ref{lem:km-cohom}
and~\ref{lem:km-smooth}, $|u_0|_j\le C_0$ for $j\le k-4$ and $|u_0|_j\le CN_0^{j+4-k}$ for
$j>k-4$. Thus in both settings $U_0\in\cU(\frac14\delta_*)$, $|U_0|_{\sigma+2}\le C$,
$|U_0|_k\le CN_0^4$ and $|U_0|_{k+1}\le CN_0^5$, with $C$ depending only on the constants
of the data. In the setting \textup{(R)}, $R(U_0)=(e_1(\theta,0),e_2(\theta,0))$ because
$P(0)=0$, so $\mathsf E(U_0)\le C\epsilon$. In the setting \textup{(F)},
$\Delta u_0=\Pi_{N_0}a-\langle a\rangle$, and
\[
 R_1(U_0)=\bigl(a(\theta+su_0)-a(\theta)\bigr)+(1-\Pi_{N_0})a+e_1(K_0,z_0),\qquad
 R_2(U_0)=e_2(K_0,z_0),
\]
while $m(U_0)=\langle\partial_pe_1(K_0,z_0)/(X_0'X'_{0+})\rangle$ because $v_0=0$. By
Lemmas~\ref{lem:km-tame}(d) and~\ref{lem:km-smooth}(c), $\mathsf E(U_0)\le
C(s+N_0^{-\bar k}+\epsilon)$.

\emph{The choice of the constants.} By the bounds above there is $C_3$, depending only
on the constants of the data, such that $|U_0|_{\sigma+2}+6\pi\le C_3$ and
$|U_0|_{k+1}+6\pi N(1+|U_0|_k)\le C_3N^5$ for all $N\ge N_0$, whatever $N_0$ is. Let
$\epsilon_2$, $C_6$ be the numbers of Lemma~\ref{lem:km-step} for this $C_3$. Let
$\kappa=\mu+24$, and note that $\bar k=\frac52\mu+26$, so
\begin{equation}\label{eq:km-exponents}
 1-\bar k+\kappa=-\tfrac32\mu-1,\qquad \bar k+8-\mu=\tfrac32\kappa-2,\qquad \kappa\le \bar k-1 .
\end{equation}
We choose $N_0$ so large that the inequalities used below hold for all $N\ge N_0$, and
then $\epsilon_0\le\epsilon_*$ and $s_0\le\min\{s_*,1/(4(C_0+2))\}$ so small that
$\mathsf E(U_0)\le N_0^{-\mu}$. This is possible
because $\bar k>\mu$. Let $N_n=N_0^{(3/2)^n}$ and $M_n=N_{n+1}$.

\emph{Induction.} We define $U_{n+1}$ as the Newton step of $U_n$ with the parameters
$N_n,M_n$, and prove by induction the following statements:
\begin{enumerate}[label=\textup{(I\arabic*)},leftmargin=*]
\item\label{km-I1} $u_n-u_0$ and $v_n$ are trigonometric polynomials of degree at most
$3N_n$, and $\langle u_n\rangle=0$;
\item\label{km-I2} $|U_n-U_0|_{\sigma+1}\le\frac14\delta_*$, hence
$U_n\in\cU(\frac12\delta_*)$;
\item\label{km-I3} $\mathsf E(U_n)\le N_n^{-\mu}$;
\item\label{km-I4} $\mathsf H(U_n)\le N_n^\kappa$.
\end{enumerate}
For $n=0$ they hold by the choices made. Assume them for $n$ and write $N=N_n$,
$E=\mathsf E(U_n)$, $H=\mathsf H(U_n)$. By \ref{km-I1} and Lemma~\ref{lem:km-smooth}(d),
\begin{gather*}
 |U_n|_{\sigma+2}\le|U_0|_{\sigma+2}+6\pi N|U_n-U_0|_{\sigma+1}\le C_3N,\\
 |U_n|_{k+1}\le|U_0|_{k+1}+6\pi N\bigl(H+|U_0|_k\bigr)\le C_3N^5H ,
\end{gather*}
where we used $|U_n-U_0|_k\le H+|U_0|_k$ and $H\ge1$.
Moreover $E\le N^{-\mu}\le\epsilon_2N^{-9}$ and $H\le N^{\bar k-1}$ by
\eqref{eq:km-exponents}. So Lemma~\ref{lem:km-step} applies. Statement \ref{km-I1} for
$n+1$ follows from (a) of the lemma, since $2M_n+1\le3N_{n+1}$. By (c) with $M=N^{3/2}$,
\[
 \mathsf E(U_{n+1})\le C_6\bigl(N^{16-2\mu}+N^{1-\bar k+\kappa}+N^{8-\bar k/2-\mu}
 +N^{9-3\bar k/2+\kappa-\mu}\bigr)\le4C_6N^{-\frac32\mu-1}\le N_{n+1}^{-\mu},
\]
because each exponent is at most $-\frac32\mu-1$ by \eqref{eq:km-exponents} and $\mu\ge40$,
and $N\ge N_0\ge4C_6$. By (b),
\[
 \mathsf H(U_{n+1})\le H+C_6(N^{\bar k+8}+N^9H)E\le N^\kappa+C_6N^{\frac32\kappa-2}
 +C_6N^{\kappa+9-\mu}\le N^{\frac32\kappa}=N_{n+1}^\kappa .
\]
Finally, by (b), $|U_{m+1}-U_m|_{\sigma+1}\le C_6N_m^{9-\mu}\le C_6N_m^{-31}$ for $m\le n$,
and the sum of these numbers is at most $2C_6N_0^{-31}\le\frac14\delta_*$. This proves
\ref{km-I2}--\ref{km-I4} for $n+1$.

\emph{Convergence.} By Lemma~\ref{lem:km-step}(b), \ref{km-I3}, \ref{km-I4} and
\eqref{eq:km-exponents}, $|U_{n+1}-U_n|_\sigma\le C_6N_n^{8-\mu}$ and
$|U_{n+1}-U_n|_k\le 2C_6N_n^{\bar k+8-\mu}$. By Lemma~\ref{lem:km-tame}(a), for $\sigma\le j\le k$,
\[
 |U_{n+1}-U_n|_j\le C\,N_n^{(8-\mu)(1-\frac{j-\sigma}{\bar k})+(\bar k+8-\mu)\frac{j-\sigma}{\bar k}}
 =C\,N_n^{8-\mu+j-\sigma}.
\]
For $j=k'=\sigma+\mu-9$ the exponent is $-1$, and $\sum_nN_n^{-1}\le2N_0^{-1}$. Hence $U_n$
converges in $C^{k'}$ to an unknown $U_\infty$ with $|U_\infty-U_0|_{k'}\le CN_0^{-1}$,
$\langle u_\infty\rangle=0$ and $|U_\infty-U_0|_{\sigma+1}\le\frac14\delta_*$. The map
$U\mapsto R(U)$ is continuous from $C^1$ to $C^0$ by Lemma~\ref{lem:km-tame}(d), and
$|R(U_n)|_0\le N_n^{-\mu}\to0$; hence $R(U_\infty)=0$, and in the same way
$m(U_\infty)=0$ in the setting \textup{(F)}. By Lemma~\ref{lem:km-lambda}, $\lambda=0$. In
the setting \textup{(R)}, $|U_\infty|_{k'}\le CN_0^{-1}\le\eta$ if $N_0$ is large. In the
setting \textup{(F)},
\[
 |U_\infty-U^{\mathrm{mod}}|_{k'}\le CN_0^{-1}
 +\bigl|\Delta^{-1}(1-\Pi_{N_0})(a-\langle a\rangle)\bigr|_{k'}
 \le CN_0^{-1}+CN_0^{k'+4-k}\le\eta
\]
if $N_0$ is large, since $k'+4<k$.
\end{proof}

\begin{remark}\label{rem:km-no-s}
In the setting \textup{(F)} the constants of Lemmas~\ref{lem:km-frame}--\ref{lem:km-step}
and of the proof above do not depend on $s$. This is the delicate point: the model twist
across the circle is $s\,c\,v$, of order $s$, and an iteration which used it would have to
divide by $s$. Here $s$ appears only as a factor: in $X'=1+su'$, in the frame $T$, in
$D$, in the identity $(\zeta_1,\zeta_2)=s\,T_+^{-1}R(U)'$, and in the coefficients of the numerical
system, where it is small. The first row of the equation of the circle is divided by $s$
exactly, by the form of the map. The twist is never inverted: the momentum equation is
solved with the auxiliary translation $\lambda$, the angle equation with the parameter $z$,
and the mean $l$ of the momentum correction is determined by the condition
$\langle S\rangle=0$, whose coefficient is $c$. The only condition on $s$ is that it be
small, $s\le s_0$, which is used for the nondegeneracy of the numerical system and for the
smallness of the starting residual $a(\theta+su_0)-a(\theta)$.
\end{remark}

\subsection{Stability}\label{ss:km-stab}
The next lemma compares an exact solution with an arbitrary unknown. It gives the
uniqueness of the circles and their Lipschitz dependence on the frequency, on all pairs of
frequencies of a closed set, without differentiating the iteration with respect to the
frequency.

\begin{lemma}[stability]\label{lem:km-stab}
Consider the setting \textup{(R)} or \textup{(F)}, with $\epsilon\le\epsilon_*$, and in the
setting \textup{(F)} $s\le s_*$ and $s(C_0+2)\le\frac14$. Let $C_2\ge1$ and let $j\ge1$
be an integer with $j+10\le k$. There are $\eta_s\in(0,\frac12\delta_*]$, depending only
on the constants of the data and on $C_2$, and $C$, depending only on the constants of the
data, on $C_2$ and on $j$, with the following property. Let $U\in\cU(\frac12\delta_*)$ be
an unknown with $R(U)=0$, $\langle u\rangle=0$, and in the setting \textup{(F)} $m(U)=0$.
Let\/ $\widetilde U$ be an unknown with $\langle\tilde u\rangle=0$,
$|\widetilde U-U|_{10}\le\eta_s$ and\/ $|U|_{j+9}+|\widetilde U|_{j+9}\le C_2$. Then
\[
 |\widetilde U-U|_j\le C\bigl(|R(\widetilde U)|_{j+8}+|m(\widetilde U)|\bigr),
\]
where the term $m(\widetilde U)$ is absent in the setting \textup{(R)}.
\end{lemma}

\begin{proof}
Let $\dot U=\widetilde U-U=(\dot u,\dot v,\dot z,\dot\lambda)$. Since
$\eta_s\le\frac12\delta_*$, for $0\le t\le1$ the curve of $U+t\dot U$, together with
$z+t\dot z$, lies in the domain of $A,B$, and the periodic part $(s(u+t\dot u),v+t\dot v,
z+t\dot z)$ has $C^1$ norm at most $C_0+Z+2$; so Lemma~\ref{lem:km-tame}(d) applies along
the segment. Let $T,S,c_z,c_\lambda$ be the functions of $U$, let
$\xi=T^{-1}(\dot u,\dot v)$, and let
\[
 Q=R(\widetilde U)-R(U)-DR(U)\dot U=R(\widetilde U)-DR(U)\dot U .
\]
Since $R(U)=0$, Lemma~\ref{lem:km-frame}(b) gives $T_+^{-1}DT=N_S$, and by
\eqref{eq:km-DR}, $DR(U)\dot U=T_+(N_S\xi-\xi_++c_z\dot z+c_\lambda\dot\lambda)$. Hence
$\xi_+-N_S\xi=b$, where $b=g+c_z\dot z+c_\lambda\dot\lambda$ and
$g=-T_+^{-1}(R(\widetilde U)-Q)$; that is, $\Delta\xi_2=b_2$ and
$\Delta\xi_1=b_1+S\xi_2$. These functions are of class $C^{j+8}$. Taking the means we get
$\langle b_2\rangle=0$ and $\langle b_1+S\xi_2\rangle=0$, and with $l=\langle\xi_2\rangle$,
$l_1=\langle\xi_1\rangle$ the uniqueness in Lemma~\ref{lem:km-cohom}(a) gives
\eqref{eq:km-xi} for the pair of inversions $\mathcal J_1=\mathcal J_2=
\Delta^{-1}(\,\cdot-\langle\cdot\rangle)$. Moreover
$\langle X'\xi_1\rangle=\langle\dot u\rangle=0$. In the setting \textup{(F)}, Taylor's
formula as in the proof of Lemma~\ref{lem:km-step} gives
$m(\widetilde U)=\langle\delta S(U)[T\xi,\dot z]\rangle+Q_S$ with $|Q_S|\le C|\dot U|_1^2$,
since $m(U)=0$. Thus $(\dot\lambda,\dot z,l,l_1)$ solves \eqref{eq:km-numbers} with
$m_g=Q_S-m(\widetilde U)$, and by Lemma~\ref{lem:km-mean}
\[
 |\dot\lambda|+|\dot z|+|l|+|l_1|\le C\bigl(|g|_9+|m(\widetilde U)|+|\dot U|_1^2\bigr).
\]
For $1\le i\le j$, by \eqref{eq:km-J}, \eqref{eq:km-xi}, Lemma~\ref{lem:km-tame} and
Lemma~\ref{lem:km-frame}(a), in which $|U|_{j+9}\le C_2$,
\[
 |\dot U|_i\le C\bigl(|\xi|_i+|\dot z|+|\dot\lambda|\bigr)\le
 C\bigl(|g|_{i+8}+|m(\widetilde U)|+|\dot U|_1^2\bigr),\qquad
 |g|_{i+8}\le C\bigl(|R(\widetilde U)|_{i+8}+|Q|_{i+8}\bigr).
\]
By Lemma~\ref{lem:km-tame}(d), as in the proof of Lemma~\ref{lem:km-step},
$|Q|_{i+8}\le C|\dot U|_0\bigl(|\dot U|_{i+8}+|\dot U|_0(1+|U|_{i+8}+|\widetilde U|_{i+8})
\bigr)$; this uses $A,B\in C^{i+10}$. With $r_i=|R(\widetilde U)|_{i+8}+|m(\widetilde U)|$
we obtain
\[
 |\dot U|_i\le C_7\bigl(r_i+|\dot U|_1\,(|\dot U|_{i+8}+|\dot U|_1)\bigr),
\]
where $C_7$ depends on the constants of the data, on $C_2$ and on $i$. For $i=1$,
$|\dot U|_9+|\dot U|_1\le2\eta_s$, so $|\dot U|_1\le C_7r_1+2C_7\eta_s|\dot U|_1$, and
$|\dot U|_1\le2C_7r_1$ if $4C_7\eta_s\le1$; this fixes $\eta_s$. For $i=j$ we use
$|\dot U|_{j+8}\le2C_2$ and $r_1\le r_j$, and obtain $|\dot U|_j\le Cr_j$.
\end{proof}

\subsection{Circles of a map with twist}\label{ss:km-regular}

\begin{theorem}[one circle with twist]\label{thm:km-regular}
Let $k_1=136$ and $k_1'=32$. Let $0<c_*\le C_P$ and $\gamma>0$. There are $\eta_0>0$ and
$C_L$, depending only on $c_*,C_P,\gamma$, and for every $\eta>0$ there is
$\epsilon>0$, depending only on $c_*,C_P,\gamma,\eta$, with the following properties.
\begin{enumerate}[label=\textup{(\alph*)},leftmargin=*]
\item \emph{Existence.} Let $\beta\in\cD(\gamma)$, let $P$ be a function on $[-1,1]$ with
$P(0)=0$, $c_*\le|P'(0)|$ and\/ $\|P\|_{C^{k_1+1}}\le C_P$, and let
$F(x,p)=(x+\beta+A(x,p),p+B(x,p))$ be an exact area preserving map of\/ $\T\times[-1,1]$,
where $A,B$ are of class $C^{k_1}$ and of period one in $x$, with
$\|(A-P,B)\|_{C^{k_1}}\le\epsilon$. Then there are functions $u,v$ of class $C^{41}$ on
$\T$ with $\langle u\rangle=0$ and\/ $|u|_{41}+|v|_{41}\le\eta$ such that
$K(\theta)=(\theta+u(\theta),v(\theta))$ satisfies $F\circ K=K(\cdot+\beta)$. The map
$\theta\mapsto\theta+u(\theta)$ is a diffeomorphism of\/ $\T$, the curve $K(\T)$ is the
graph of the function $v\circ(\id+u)^{-1}$, and $F$ restricted to it is conjugate by $K$ to
the rotation by $\beta$.
\item \emph{Uniqueness.} If $\tilde u,\tilde v$ are functions of class $C^{10}$ with\/
$|\tilde u|_{10}+|\tilde v|_{10}\le\eta_0$ such that
$\widetilde K(\theta)=(\theta+\tilde u(\theta),\tilde v(\theta))$ satisfies
$F\circ\widetilde K=\widetilde K(\cdot+\beta)$, then
$\widetilde K(\theta)=K(\theta+\langle\tilde u\rangle)$ for all $\theta$.
\item \emph{Lipschitz dependence on the frequency.} Let\/ $\mathcal B\subset\cD(\gamma)$,
and for $\beta\in\mathcal B$ let $P_\beta$ and $F_\beta=(x+\beta+A_\beta,p+B_\beta)$ be as
in \textup{(a)}. Assume that for $\beta,\beta'\in\mathcal B$
\[
 \|P_\beta-P_{\beta'}\|_{C^{k_1}}\le L_P|\beta-\beta'|,\qquad
 \|(A_\beta-P_\beta-A_{\beta'}+P_{\beta'},\ B_\beta-B_{\beta'})\|_{C^{k_1-1}}
 \le L|\beta-\beta'| .
\]
Then the functions $u_\beta,v_\beta$ of \textup{(a)} satisfy
\[
 |u_\beta-u_{\beta'}|_{k_1'}+|v_\beta-v_{\beta'}|_{k_1'}\le
 C_L\bigl(L+(1+L_P)\eta\bigr)|\beta-\beta'| .
\]
\end{enumerate}
\end{theorem}

\begin{proof}
We use the setting \textup{(R)} with $k=k_1=136$, whose constants of the data are
$k_1,\gamma,c_*,C_P$. Proposition~\ref{prop:km-iteration} with $\mu=40$ applies, since
$\sigma+\frac52\mu+26=136$ and $\sigma+\mu-9=41$. Let $\eta_s$ be the number of
Lemma~\ref{lem:km-stab} for $C_2=1$, and let $\eta_0=\frac13\eta_s$; then
$\eta_0\le\frac16\delta_*$.

We may assume $\eta\le\eta_0$: for $\eta>\eta_0$ we take the number $\epsilon$ of
$\eta_0$, and all the conclusions remain true.

(a) Let $\epsilon=\min\{\epsilon_0,\epsilon_*,1\}$, where $\epsilon_0$ is the number of
Proposition~\ref{prop:km-iteration} for the given $\eta$. The proposition gives
$U_\infty=(u,v,0)$ with $R(U_\infty)=0$, $\lambda=0$, $\langle u\rangle=0$ and
$|U_\infty|_{41}\le\eta$; by \eqref{eq:km-residual}, $F\circ K=K(\cdot+\beta)$. Since
$1+u'\ge1-\eta>0$, the map $\id+u$ is a diffeomorphism, and the rest follows.

(b) Let $\tau=\langle\tilde u\rangle$ and $\widetilde U=(\tilde u(\cdot-\tau)-\tau,
\tilde v(\cdot-\tau),0)$. Then $\widetilde K(\theta-\tau)=(\theta+\tilde u(\theta-\tau)
-\tau,\tilde v(\theta-\tau))$ is the curve of $\widetilde U$, it satisfies the same
equation, so $R(\widetilde U)=0$, and the mean of its first function is zero. Moreover
$|\widetilde U|_{10}\le2\eta_0$, $|U_\infty|_{10}\le\eta_0$, so
$|\widetilde U-U_\infty|_{10}\le3\eta_0=\eta_s$ and
$|U_\infty|_{10}+|\widetilde U|_{10}\le1$. Lemma~\ref{lem:km-stab} with $j=1$ gives
$\widetilde U=U_\infty$, that is, $\widetilde K(\theta-\tau)=K(\theta)$.

(c) Let $\beta,\beta'\in\mathcal B$, $U=(u_\beta,v_\beta,0)$ and
$\widetilde U=(u_{\beta'},v_{\beta'},0)$. We regard $\widetilde U$ as an unknown for the
map $F_\beta$, with the residual $R_\beta(\widetilde U)$ computed with $A_\beta$, $B_\beta$
and the translation by $\beta$. Since $R_{\beta'}(\widetilde U)=0$,
\[
 R_\beta(\widetilde U)=\begin{pmatrix}(A_\beta-A_{\beta'})(\widetilde K)
 +u_{\beta'}(\cdot+\beta')-u_{\beta'}(\cdot+\beta)\\
 (B_\beta-B_{\beta'})(\widetilde K)+v_{\beta'}(\cdot+\beta')-v_{\beta'}(\cdot+\beta)
 \end{pmatrix} .
\]
Let $G=P_\beta-P_{\beta'}$; since $G(0)=0$,
$G(v_{\beta'})=v_{\beta'}\int_0^1G'(tv_{\beta'})\,dt$,
and by Lemma~\ref{lem:km-tame}, $|G(v_{\beta'})|_{40}\le C\|G\|_{C^{41}}|v_{\beta'}|_{40}
\le CL_P\eta|\beta-\beta'|$. The remaining part of $(A_\beta-A_{\beta'})(\widetilde K)$
and the term with $B$ are bounded in $C^{40}$ by $CL|\beta-\beta'|$, since
$40\le k_1-1$, and the differences of the translates are bounded by
$|U_{\beta'}|_{41}|\beta-\beta'|\le\eta|\beta-\beta'|$. Thus
$|R_\beta(\widetilde U)|_{40}\le C(L+(1+L_P)\eta)|\beta-\beta'|$. Since
$|U|_{41}+|\widetilde U|_{41}\le2\eta\le1$ and $|\widetilde U-U|_{10}\le2\eta\le\eta_s$,
Lemma~\ref{lem:km-stab} with $j=k_1'=32$ and $C_2=1$ gives the assertion, with $C_L$
depending only on $c_*,C_P,\gamma$.
\end{proof}

\begin{theorem}[a family of circles of a twist map]\label{thm:km-family}
Let $0<c_*\le C_*$, $C_\varpi>0$, $\varrho>0$ and $\gamma_0,\eta\in(0,1)$. There is
$\epsilon>0$, depending only on these numbers, with the following property. Let $p_1\le
p_2$, let\/ $\mathsf J=[p_1-2\varrho,p_2+2\varrho]$, let $\varpi$ be a function on\/
$\mathsf J$ with $c_*\le\varpi'\le C_*$ and\/ $\|\varpi'\|_{C^{k_1}}\le C_\varpi$, and let
\[
 F(x,p)=\bigl(x+\varpi(p)+A(x,p),\ p+B(x,p)\bigr)
\]
be an exact area preserving map of\/ $\T\times\mathsf J$, where $A,B$ are of class
$C^{k_1}$ and of period one in $x$, with\/ $\|(A,B)\|_{C^{k_1}}\le\epsilon$. Then there is
a closed set\/ $\mathsf D\subset[p_1-\varrho,p_2+\varrho]$ without isolated points, whose
complement in this interval has measure at most $\gamma_0(p_2-p_1+2\varrho)$, and for every
$p_\circ\in\mathsf D$ there are a function $u_{p_\circ}$ of class $C^1$ on $\T$ and a
diffeomorphism $X_{p_\circ}$ of\/ $\R$ with $X_{p_\circ}(\theta+1)=X_{p_\circ}(\theta)+1$,
such that:
\begin{enumerate}[label=\textup{(\alph*)},leftmargin=*]
\item the number $\varpi(p_\circ)$ is irrational, the circle
$\Gamma(p_\circ)=\{p=p_\circ+u_{p_\circ}(x)\}$ is invariant under $F$, and
$F\bigl(X_{p_\circ}(\theta),\,p_\circ+u_{p_\circ}(X_{p_\circ}(\theta))\bigr)$ is the point
of the same form with $\theta+\varpi(p_\circ)$ in place of $\theta$; in particular $F$ on
$\Gamma(p_\circ)$ is conjugate to the rotation by $\varpi(p_\circ)$, which is the rotation
number of the lift $F$ on $\Gamma(p_\circ)$;
\item $\|u_{p_\circ}\|_{C^1}\le\eta$, and\/
$|u_{p_\circ}(x)-u_{p_\circ'}(x)|\le\eta\,|p_\circ-p_\circ'|$ for
$p_\circ,p_\circ'\in\mathsf D$ and all $x$.
\end{enumerate}
The number $\epsilon$ does not depend on $p_1,p_2$, nor on $\varpi$ except through the
bounds for $\varpi'$.
\end{theorem}

\begin{proof}
\emph{The measure.} Let $\ell=p_2-p_1+2\varrho\ge2\varrho$ and
$\mathsf I_0=[p_1-\varrho,p_2+\varrho]$. For an interval\/ $\mathsf J'$ of length $L'$ and
an integer $l\ge1$, the set of $\beta\in\mathsf J'$ with $\|l\beta\|_{\R/\Z}<\gamma/l^2$ is
covered by the intervals of length $2\gamma/l^3$ centred at the points $m/l$, $m\in\Z$, at
most $lL'+2$ of which meet\/ $\mathsf J'$. Hence
\[
 |\mathsf J'\setminus\cD(\gamma)|\le\sum_{l\ge1}(lL'+2)\frac{2\gamma}{l^3}
 \le6\gamma\,(L'+1) .
\]
The image $\varpi(\mathsf I_0)$ is an interval of length at most $C_*\ell$, and since
$\varpi'\ge c_*$, the set $\mathsf D_0=\{p_\circ\in\mathsf
I_0:\varpi(p_\circ)\in\cD(\gamma)\}$,
which is closed, satisfies
\[
 |\mathsf I_0\setminus\mathsf D_0|\le\frac{6\gamma(C_*\ell+1)}{c_*}
 \le\frac{6\gamma}{c_*}\Bigl(C_*+\frac1{2\varrho}\Bigr)\ell=\gamma_0\,\ell,\qquad
 \gamma=\frac{\gamma_0\,c_*}{6(C_*+1/(2\varrho))} .
\]
Let\/ $\mathsf D$ be the set of the points $p\in\mathsf D_0$ such that
$|\mathsf D_0\cap(p-r,p+r)|>0$ for all $r>0$. It is closed and contained in\/ $\mathsf D_0$.
The set\/ $\mathsf D_0\setminus\mathsf D$ is covered by the intervals with rational ends
which meet\/ $\mathsf D_0$ in a null set, so it is a null set, and\/
$|\mathsf I_0\setminus\mathsf D|\le\gamma_0\ell$. If $p\in\mathsf D$ were isolated, an
interval around $p$ would meet\/ $\mathsf D_0$ only in $\{p\}\cup(\mathsf D_0\setminus
\mathsf D)$, a null set, which contradicts $p\in\mathsf D$.

\emph{Rescaled maps.} For $p_\circ\in\mathsf I_0$ let $\beta=\varpi(p_\circ)$ and
$t=(p-p_\circ)/\varrho$. In the variables $(x,t)$, $|t|\le1$, the map $F$ is
$\widehat F(x,t)=(x+\beta+\widehat A,\ t+\widehat B)$ with
\[
 \widehat A(x,t)=P_{p_\circ}(t)+A(x,p_\circ+\varrho t),\quad
 P_{p_\circ}(t)=\varpi(p_\circ+\varrho t)-\varpi(p_\circ),\quad
 \widehat B(x,t)=\varrho^{-1}B(x,p_\circ+\varrho t).
\]
It is area preserving, and it is exact: $\widehat F^*(t\,dx)-t\,dx
=\varrho^{-1}\bigl(d\varphi-p_\circ\,d(\varpi(p)+A)\bigr)$, and $\varpi(p)+A$ is a
function on the annulus. We have $P_{p_\circ}(0)=0$,
$P_{p_\circ}'(0)=\varrho\varpi'(p_\circ)\ge\varrho c_*$, and
$\|P_{p_\circ}\|_{C^{k_1+1}}\le C_P':=(1+\varrho)^{k_1+1}(C_*+C_\varpi)$, while
$\|(\widehat A-P_{p_\circ},\widehat B)\|_{C^{k_1}}\le c_\varrho\epsilon$ with
$c_\varrho=(1+\varrho)^{k_1}(1+1/\varrho)$. For $p_\circ,p_\circ'\in\mathsf I_0$ the mean
value theorem gives
\[
 \|P_{p_\circ}-P_{p_\circ'}\|_{C^{k_1}}\le2(1+\varrho)^{k_1}C_\varpi|p_\circ-p_\circ'|,
 \quad
 \|(\widehat A-P)_{p_\circ}-(\widehat A-P)_{p_\circ'},\ \widehat B_{p_\circ}
 -\widehat B_{p_\circ'}\|_{C^{k_1-1}}\le c_\varrho\epsilon|p_\circ-p_\circ'|,
\]
and $|p_\circ-p_\circ'|\le|\beta-\beta'|/c_*$. So the family indexed by
$\beta\in\varpi(\mathsf D)\subset\cD(\gamma)$ satisfies the hypotheses of
Theorem~\ref{thm:km-regular}(c) with $L_P=2(1+\varrho)^{k_1}C_\varpi/c_*$ and
$L=c_\varrho\epsilon/c_*$.

\emph{The circles.} Let $\eta_0$, $C_L$ be the numbers of Theorem~\ref{thm:km-regular} for
the constants $\varrho c_*$, $C_P'$, $\gamma$, let
\[
 \eta'=\min\Bigl\{\eta_0,\ \frac{\eta}{4\varrho},\
 \frac{\eta}{4\varrho C_LC_*(1+L_P)}\Bigr\},
\]
and let $\epsilon$ be so small that $c_\varrho\epsilon$ is at most the number $\epsilon$ of
Theorem~\ref{thm:km-regular} for $\eta'$ and that
$2\varrho C_LC_*c_\varrho\epsilon/c_*\le\frac14\eta$. For $p_\circ\in\mathsf D$ the
theorem gives $u_\beta,v_\beta$ with
$|u_\beta|_{41}+|v_\beta|_{41}\le\eta'$. Let $X_{p_\circ}=\id+u_\beta$ and
$u_{p_\circ}=\varrho\,v_\beta\circ X_{p_\circ}^{-1}$. Then (a) is the equation
$\widehat F\circ K=K(\cdot+\beta)$ written in the variables $(x,p)$, and $\beta$ is
irrational. By \eqref{eq:km-residual} the first coordinate of the $n$-th iterate of the
point with the parameter $\theta$ is $X_{p_\circ}(\theta+n\beta)$, so the rotation number
of the lift is $\beta$. Next, $\|u_{p_\circ}\|_{C^1}\le\varrho(|v_\beta|_0+2|v_\beta'|_0)
\le2\varrho\eta'\le\frac12\eta$. Finally, let $p_\circ,p_\circ'\in\mathsf D$,
$\beta=\varpi(p_\circ)$, $\beta'=\varpi(p_\circ')$. For $y\in\R$ let
$\theta=X_{p_\circ}^{-1}(y)$, $\theta'=X_{p_\circ'}^{-1}(y)$; then
$X_{p_\circ}(\theta)-X_{p_\circ}(\theta')=u_{\beta'}(\theta')-u_\beta(\theta')$, and since
$X_{p_\circ}'\ge\frac12$, $|\theta-\theta'|\le2|u_\beta-u_{\beta'}|_0$. Hence, by
Theorem~\ref{thm:km-regular}(c),
\begin{multline*}
 |u_{p_\circ}(y)-u_{p_\circ'}(y)|\le\varrho\bigl(|v_\beta-v_{\beta'}|_0
 +2|v_\beta|_1|u_\beta-u_{\beta'}|_0\bigr)\\
 \le2\varrho C_L\bigl(L+(1+L_P)\eta'\bigr)C_*|p_\circ-p_\circ'|\le\eta|p_\circ-p_\circ'| ,
\end{multline*}
by the choices of $\eta'$ and $\epsilon$. None of the numbers depends on $p_1,p_2$ or on
$\varpi$ except through $c_*,C_*,C_\varpi$.
\end{proof}

\subsection{From a power to one step}\label{ss:km-power}

\begin{lemma}[a graph criterion]\label{lem:km-graph}
Let\/ $I$ be an interval and let $f(x,p)=(x+\omega(p)+A(x,p),\ p+B(x,p))$ be a map of
class $C^1$ on $\R\times I$, with $A,B$ of period one in $x$. Let\/ $\Gamma$ be the graph of
a Lipschitz function $\gamma$ on $\T$ with values in\/ $I$ and with Lipschitz constant
$\eta_\Gamma$, and assume $|A_x|+(|\omega'|+|A_p|)\eta_\Gamma\le\frac12$ on $\R\times I$.
Then $f(\Gamma)$ is the graph of a continuous function on $\T$.
\end{lemma}

\begin{proof}
The function $c_1(x)=x+\omega(\gamma(x))+A(x,\gamma(x))$ is Lipschitz, and its derivative,
which exists almost everywhere, is at least $1-|A_x|-(|\omega'|+|A_p|)|\gamma'|\ge\frac12$.
Hence $c_1$ is an increasing homeomorphism of\/ $\R$ with $c_1(x+1)=c_1(x)+1$, and $f(\Gamma)$
is the graph of $c_2\circ c_1^{-1}$, where $c_2(x)=\gamma(x)+B(x,\gamma(x))$.
\end{proof}

\begin{lemma}[from a power to one step]\label{lem:km-power}
Let\/ $\mathbb A=\T\times I$, where $I$ is a compact interval, and let $f:\mathbb A\to
\T\times\R$ be an embedding of class $C^1$ which is exact in the sense of
Definition~\ref{def:km-exact}, with the lift $\tilde f$. Let $N\ge1$ and let\/ $\Gamma$ be
the graph of a Lipschitz function $\gamma$ on $\T$, contained in the interior of\/
$\mathbb A$, such that $f^i(\Gamma)\subset\mathbb A$ for $0\le i\le N-1$ and
$f^N(\Gamma)=\Gamma$. Assume:
\begin{enumerate}[label=\textup{(\roman*)},leftmargin=*]
\item there are an irrational number $\alpha$ and a homeomorphism $h:\Gamma\to\T$ which
preserves the orientation \textup{(}$\Gamma$ being oriented by $x$\textup{)}, with
$h\circ f^N=R_\alpha\circ h$ on\/ $\Gamma$, where $R_\alpha$ is the rotation by $\alpha$;
\item $f(\Gamma)$ is the graph of a function on $\T$.
\end{enumerate}
Then $f(\Gamma)=\Gamma$, and $h\circ f\circ h^{-1}=R_\tau$ for a number $\tau$ with
$N\tau\equiv\alpha\pmod1$. Let\/ $\widetilde\Gamma\subset\R\times I$ be the lift of\/
$\Gamma$. Then $\tilde f(\widetilde\Gamma)=\widetilde\Gamma$, and if for some
$y\in\widetilde\Gamma$ the limit $\rho_N=\lim_n\bigl(x(\tilde f^{nN}(y))-x(y)\bigr)/n$
exists, then for every $y\in\widetilde\Gamma$ the rotation number
$\lim_n\bigl(x(\tilde f^n(y))-x(y)\bigr)/n$ exists and equals $\rho_N/N$, and
$\tau\equiv\rho_N/N\pmod1$.
\end{lemma}

\begin{proof}
\emph{The curves meet.} The map $f^N$ is defined on $f(\Gamma)$, since
$f^i(f(\Gamma))=f^{i+1}(\Gamma)\subset\mathbb A$ for $i\le N-1$, and
$f^N(f(\Gamma))=f(f^N(\Gamma))=f(\Gamma)$. Suppose that $f(\Gamma)\cap\Gamma=\varnothing$.
By (ii), $f(\Gamma)$ is the graph of a function $\tilde\gamma$, which is continuous because
its graph is compact. The function $\tilde\gamma-\gamma$ does not vanish, so it has a
constant sign, say $\tilde\gamma>\gamma$. Let
$c(x)=\tilde f(x,\gamma(x))=(c_1(x),c_2(x))$. Since $f$ is injective and $f(\Gamma)$ is a
graph, $c_1$ induces an injective continuous map of\/ $\T$, and $c_1(x+1)=c_1(x)+1$; hence
$c_1$ is an increasing Lipschitz homeomorphism of\/ $\R$, and $c_2=\tilde\gamma\circ c_1$.
The function $x\mapsto\varphi(x,\gamma(x))$ is Lipschitz and periodic, and almost everywhere
its derivative is $(\tilde f^*(p\,dx)-p\,dx)(1,\gamma')=c_2c_1'-\gamma$. Integrating over a
period and changing the variable,
\[
 0=\int_0^1\bigl(c_2(x)c_1'(x)-\gamma(x)\bigr)dx=\int_0^1\tilde\gamma(y)\,dy
 -\int_0^1\gamma(x)\,dx>0 ,
\]
a contradiction.

\emph{Invariance.} The set $\Gamma\cap f(\Gamma)$ is closed, nonempty, and mapped into
itself by $f^N$. By (i) every forward orbit of $f^N$ on $\Gamma$ is dense in $\Gamma$, so
$\Gamma\subset f(\Gamma)$. Since both curves are graphs over $\T$, $f(\Gamma)=\Gamma$. The
lift $\tilde f(\widetilde\Gamma)$ is a connected lift of\/ $\Gamma$ which is invariant
under the translation by $(1,0)$, so it equals $\widetilde\Gamma$.

\emph{The rotation.} The homeomorphism $g=h\circ f|_\Gamma\circ h^{-1}$ of\/ $\T$ commutes
with $R_\alpha$, because $f$ commutes with $f^N$ on $\Gamma$. Let $G$ be a lift of $g$.
Then $G(y+\alpha)$ and $G(y)+\alpha$ are lifts of the same map, so
$G(y+\alpha)=G(y)+\alpha+m$ with an integer $m$, and $G(y+n\alpha)=G(y)+n(\alpha+m)$. If
$g$ reversed the orientation, $G+\id$ would be periodic, hence bounded, and
$G(y+n\alpha)+y+n\alpha=G(y)+y+n(2\alpha+m)$ would force $2\alpha+m=0$, which is
impossible since $\alpha$ is irrational. So $G-\id$ is periodic and bounded, hence $m=0$,
and $G-\id$ is invariant under the translation by $\alpha$; its values on the dense orbits
of $R_\alpha$ are constant, so $G=\id+\tau$. Then $R_\tau^N=h\circ f^N\circ h^{-1}=R_\alpha$.

\emph{Rotation numbers.} Let $F_\Gamma(x)$ be the first coordinate of
$\tilde f(x,\gamma(x))$; it is the lift of the circle map $f|_\Gamma$ in the coordinate $x$,
and $F_\Gamma^n(x)$ is the first coordinate of $\tilde f^n(x,\gamma(x))$. Let\/
$\widetilde H$ be the increasing lift of the homeomorphism $x\mapsto h(x,\gamma(x))$ of
$\T$. Then $\widetilde H\circ F_\Gamma=\widetilde H+\tau+m'$ for an integer $m'$, so
$\widetilde H(F^n_\Gamma(x))=\widetilde H(x)+n(\tau+m')$, and since $\widetilde H-\id$ is
bounded, $(F_\Gamma^n(x)-x)/n\to\tau+m'$ for every $x$. Hence
$\rho_N=N(\tau+m')$.
\end{proof}

Exactness is used in the first step only, and there only along the curve $\Gamma$, whose
images under $f,\dots,f^{N-1}$ stay in the annulus on which the primitive $\varphi$ is
defined.

\subsection{The proof of Theorem~\ref{thm:ring-kam}}\label{ss:km-ring}

\begin{lemma}[flows over a bounded time]\label{lem:km-flow}
Let $r\ge1$, $M\ge1$ and $T_0>0$. There is $C_{\mathrm{fl}}\ge1$, depending only on $r,M,T_0$,
with the following property. Let\/ $I$ be an interval, $\nu$ a function of class $C^{r+1}$
on\/ $I$ with $|\nu^{(i)}|\le M$ for $1\le i\le r+1$, and $W(t,a,p)$ a vector field on
$[0,T_0]\times\R\times I$, of period one in $a$, which is continuous together with its
derivatives with respect to $(a,p)$ of orders at most $r$, with
$\delta=\sup_t\|W(t,\cdot)\|_{C^r}\le1$. Let\/ $I'$ be the set of the points of\/ $I$ whose
distance from $\R\setminus I$ is greater than $T_0\delta$, and let $\Phi_t$ be the map of
the solutions of $\dot y=V(t,y)=(\nu(p),0)+W(t,y)$ from the time $0$ to the time $t$.
\begin{enumerate}[label=\textup{(\alph*)},leftmargin=*]
\item For $y\in\R\times I'$ the solution is defined and lies in $\R\times I$ for $0\le t\le
T_0$, and\/ $\|\Phi_t-\Phi^0_t\|_{C^r(\R\times I')}\le C_{\mathrm{fl}}\,\delta$, where
$\Phi^0_t(a,p)=(a+t\nu(p),p)$.
\item If $V$ is the Hamiltonian field $(\partial_p\hat h,-\partial_a\hat h)$ of a function
$\hat h(t,a,p)$ of period one in $a$ which is of class $C^2$ in $(a,p)$, with the second
derivatives continuous in $(t,a,p)$, then $\Phi_t$ preserves the area and
$\Phi_t^*(p\,da)-p\,da=d\mathsf L_t$, where $\mathsf L_t(y)$ is the integral of
$p\,da-\hat h\,dt$ along the solution from $(0,y)$ to $(t,\Phi_t(y))$; the function
$\mathsf L_t$ is of class $C^1$ and of period one in $a$.
\end{enumerate}
\end{lemma}

\begin{proof}
(a) The $p$-component of $V$ is bounded by $\delta$, so a solution starting in
$\R\times I'$ stays in $\R\times I$ up to the time $T_0$, and its $a$-component grows at
most linearly; hence it is defined on $[0,T_0]$. By the theorem on the differentiable
dependence on the initial data \textup{(}\cite[Chap.~V, \S\S3--4]{Hartman02}\textup{)}, the
solution $Z(t,y)=\Phi_t(y)$ is of class $C^r$ in $y$, its derivatives
are continuous in $(t,y)$, and the derivatives $D^iZ$, $1\le i\le r$, satisfy the
equations obtained by differentiating $\dot Z=V(t,Z)$; by the formula of Fa\`a di Bruno
\[
 \frac d{dt}D^iZ=DV(t,Z)\,D^iZ+\sum D^mV(t,Z)\bigl[D^{j_1}Z,\dots,D^{j_m}Z\bigr],
\]
the sum being over $2\le m\le i$ and $j_1+\dots+j_m=i$, $j_a\ge1$, with universal
coefficients. The derivatives $D^mV$, $1\le m\le r$, are bounded by $M+1$. By Gronwall's
inequality and induction on $i$, $|D^iZ|\le C$ for $t\le T_0$, $1\le i\le r$; the same
holds for $Z^0=\Phi^0_t$. Now
$\frac d{dt}(Z-Z^0)=\bigl(V^0(Z)-V^0(Z^0)\bigr)+W(t,Z)$ with $V^0=(\nu(p),0)$. The
$p$-component of $Z-Z^0$ is bounded by $\delta t$, so the $a$-component is bounded by
$(Mt^2+t)\delta$. Differentiating $i$ times, the term with $W$ contributes at most
$C\delta$, by the formula of Fa\`a di Bruno and the bounds for $D^jZ$; the difference of
the terms with $V^0$ is bounded by $C(|Z-Z^0|+\sum_{j\le i}|D^jZ-D^jZ^0|)$, because
$D^mV^0$, $m\le r$, is Lipschitz with the constant $M$. Gronwall's inequality applied to
$\sum_{j\le i}|D^j(Z-Z^0)|$ gives the bound $C\delta$.

(b) Liouville's formula $\frac d{dt}\det D\Phi_t=(\operatorname{div}V)\det D\Phi_t$ and
$\operatorname{div}V=0$ give the first assertion. Let $\tau\mapsto y(\tau)$ be a curve of
class $C^1$ and $(a(t,\tau),p(t,\tau))$ the corresponding solutions. The mixed derivatives
$\partial_\tau\partial_ta$ and $\partial_t\partial_\tau a$ exist, are continuous and are
equal, since $\partial_ta=\partial_p\hat h(t,a,p)$ is of class $C^1$ in $\tau$ and
$\partial_\tau a$ satisfies the equation in variations. Hence, by Hamilton's equations,
\[
 \partial_\tau\int_0^t\bigl(p\,\partial_ta-\hat h\bigr)dt
 =\int_0^t\bigl(\partial_\tau p\,\partial_ta+p\,\partial_t\partial_\tau a
 -\partial_a\hat h\,\partial_\tau a-\partial_p\hat h\,\partial_\tau p\bigr)dt
 =\bigl[p\,\partial_\tau a\bigr]_0^t ,
\]
which is the identity $d\mathsf L_t=\Phi_t^*(p\,da)-p\,da$. The function $\mathsf L_t$ is of
period one in $a$ because the system commutes with the translation of $a$ by one.
\end{proof}

\begin{proof}[Proof of Theorem~\textup{\ref{thm:ring-kam}}]
We put $k_{\mathrm K}=k_1+1=137$. The theorem is understood, as Definition~\ref{def:ring-twist}
is, for functions $g$ which are continuous together with their derivatives with respect to
$(a,p)$ of orders at most $k_{\mathrm K}$; this is what makes the restricted system a system
with unique solutions depending smoothly on the initial data. The step $f$ is the map of
the solutions of the restricted system from
$s=0$ to $s=d$, and its lift is the time-$d$ map of the system lifted to $\R\times\mathsf P$.
Let $\mathsf t_\pm$, $C_{\mathsf h}$, $\varrho$, $\gamma_{\mathrm K}$, $\epsilon$ be
given, and let
\[
 \eta_1=\min\Bigl\{\epsilon,\ \frac1{4\mathsf t_+},\ \frac\varrho8\Bigr\}.
\]
Let $\epsilon_{\mathrm{fam}}$ be the number of Theorem~\ref{thm:km-family} for the
constants $c_*=\mathsf t_-$, $C_*=2\mathsf t_+$, $C_\varpi=2C_{\mathsf h}$, $\frac34\varrho$
in place of $\varrho$, $\gamma_0=\gamma_{\mathrm K}$ and $\eta_1$ in place of $\eta$, and let
$C_{\mathrm{fl}}$ be the number of Lemma~\ref{lem:km-flow} for $r=k_1$,
$M=\max\{1,C_{\mathsf h}\}$, $T_0=2$. We put
\[
 \varepsilon_{\mathrm K}=\min\Bigl\{\frac\varrho{16},\ \frac{\epsilon_{\mathrm{fam}}}
 {C_{\mathrm{fl}}},\ \frac1{8C_{\mathrm{fl}}}\Bigr\};
\]
it depends only on $\mathsf t_\pm$, $C_{\mathsf h}$, $\varrho$, $\gamma_{\mathrm K}$,
$\epsilon$. Let $d$, $p_1\le p_2$, $\mathsf h$ and $g$ be as in the theorem, and let
$\mathsf J=[p_1-2\varrho,p_2+2\varrho]$, $\mathsf I'=[p_1-\frac74\varrho,
p_2+\frac74\varrho]$ and $N=\lceil1/d\rceil$, so that $1\le Nd<2$.

\emph{The power.} The restricted system is $\dot y=(\nu(p),0)+W$ with $\nu=\mathsf h'$ and
$W=(\partial_pg,-\partial_ag)$. Here $\nu$ is of class $C^{k_1+1}$ and
$|\nu^{(i)}|=|\mathsf h^{(i+1)}|\le C_{\mathsf h}$ for $1\le i\le k_1+1$, since
$\|\mathsf h''\|_{C^{k_{\mathrm K}-1}}\le C_{\mathsf h}$ and $k_{\mathrm K}-1=k_1$; this
bound, with the twist bounds, is all that the proof uses of\/ $\mathsf h$. Moreover
$\sup_s\|W(s,\cdot)\|_{C^{k_1}(\R\times\mathsf J)}\le\varepsilon_{\mathrm K}$, because the
norms of $g$ are taken on $(\R/d\Z)\times\T\times\mathsf P$ and\/ $\mathsf J\subset\mathsf P$.
Lemma~\ref{lem:km-flow} with the interval\/ $\mathsf J$ applies; since $2\varepsilon_{\mathrm K}<\frac14\varrho$, the set\/
$\mathsf I'$ is contained in the set of the lemma. Since $g$ has the period $d$ in $s$, the
solution starting at the time $id$ is the translate in time of the solution starting at
the time $0$; hence the step $f$ is defined at the points $\Phi_{id}(y)$, $i<N$,
$y\in\R\times\mathsf I'$, and $f^N=\Phi_{Nd}$ there. By the lemma,
\[
 f^N(a,p)=\bigl(a+Nd\,\mathsf h'(p)+A(a,p),\ p+B(a,p)\bigr),\qquad
 \|(A,B)\|_{C^{k_1}(\R\times\mathsf I')}\le C_{\mathrm{fl}}\varepsilon_{\mathrm K}
 \le\epsilon_{\mathrm{fam}},
\]
with $A,B$ of period one in $a$, and $f^N$ and $f$ are exact and area preserving on
$\T\times\mathsf I'$, with the primitives $\mathsf L_{Nd}$ and $\mathsf L_d$.

\emph{The circles of the power.} We apply Theorem~\ref{thm:km-family} to $f^N$ with
$\varpi=Nd\,\mathsf h'$ and with the numbers $p_1-\frac14\varrho\le p_2+\frac14\varrho$ and
$\frac34\varrho$ in place of $p_1\le p_2$ and $\varrho$; the interval of the theorem is
then\/ $\mathsf I'$, and $\mathsf t_-\le\varpi'\le2\mathsf t_+$,
$\|\varpi'\|_{C^{k_1}}\le2C_{\mathsf h}$. We obtain a closed set\/
$\mathsf D_{\mathrm K}\subset[p_1-\varrho,p_2+\varrho]$ without isolated points, whose
complement in this interval has measure at most
$\gamma_{\mathrm K}(p_2-p_1+\frac12\varrho+\frac32\varrho)
=\gamma_{\mathrm K}(p_2-p_1+2\varrho)$, and for $p_\circ\in\mathsf D_{\mathrm K}$ circles
$\Gamma(p_\circ)=\{p=p_\circ+u_{p_\circ}(a)\}$ invariant under $f^N$, with
$\|u_{p_\circ}\|_{C^1}\le\eta_1\le\epsilon$ and
$|u_{p_\circ}(a)-u_{p_\circ'}(a)|\le\eta_1|p_\circ-p_\circ'|$. This is (b). On
$\Gamma(p_\circ)$ the map $f^N$ is conjugate to the rotation by the irrational number
$\beta=Nd\,\mathsf h'(p_\circ)$ by the orientation preserving homeomorphism
$h(X_{p_\circ}(\theta),p_\circ+u_{p_\circ}(X_{p_\circ}(\theta)))=\theta\bmod1$, and the
rotation number of the lift $f^N$ on it is $\beta$.

\emph{One step.} We apply Lemma~\ref{lem:km-power} to the step $f$ on\/
$\mathbb A=\T\times\mathsf I'$; it is an embedding of class $C^1$, since its inverse is the
map of the solutions backwards in time. The circle $\Gamma=\Gamma(p_\circ)$ lies in
$\T\times[p_1-\frac98\varrho,p_2+\frac98\varrho]$, and a solution changes $p$ by at most
$2\varepsilon_{\mathrm K}\le\frac18\varrho$ during the time $2$, so
$f^i(\Gamma)\subset\mathbb A$ for $i\le N$. Hypothesis (i) was just verified. For (ii), by
Lemma~\ref{lem:km-flow} with $t=d$, $f(a,p)=(a+d\,\mathsf h'(p)+A_1,p+B_1)$ with
$\|(A_1,B_1)\|_{C^1}\le C_{\mathrm{fl}}\varepsilon_{\mathrm K}\le\frac18$, and
\[
 |\partial_aA_1|+\bigl(d\,|\mathsf h''|+|\partial_pA_1|\bigr)\eta_1
 \le\tfrac18+\bigl(\mathsf t_++\tfrac18\bigr)\eta_1\le\tfrac18+\tfrac14+\tfrac18
 =\tfrac12 ,
\]
since $\mathsf t_+\eta_1\le\frac14$ and $\eta_1\le\epsilon<1$. Lemma~\ref{lem:km-graph}
gives (ii). By Lemma~\ref{lem:km-power},
$f(\Gamma)=\Gamma$, $f$ on $\Gamma$ is conjugate to a rotation $R_\tau$, and the rotation
number of the lift $f$ on $\Gamma$ is $\beta/N=d\,\mathsf h'(p_\circ)\equiv\tau\pmod1$,
which is irrational. This is (a). None of the choices depends on $d$, $p_1$, $p_2$, or on
$\mathsf h$ and $g$ except through the bounds of the theorem.
\end{proof}

\subsection{The circle with zero mean twist}\label{ss:km-fold}

\begin{theorem}[a circle with zero mean twist]\label{thm:km-fold}
Let $k_{\mathrm F}=1386$ and $k_{\mathrm F}'=541$. Let $0<c_*\le C_*$, $C_a>0$, $R\ge3$, $Z\ge4$ and
$\gamma>0$ be given; we call them the constants of the data. There are $\eta_1>0$ and
$C_F$, depending only on the constants of the data, and for every $\eta\in(0,\eta_1]$ there
are $s_0>0$ and $\epsilon_0>0$, depending only on the constants of the data and on
$\eta$, with the following property. Let $s\in(0,s_0]$, $w\in(0,1]$ \textup{(}in the
application $w=s^{3/4}$\textup{)}, and let\/ $\mathcal B\subset\cD(\gamma)$. For
$\beta\in\mathcal B$ and $|z|\le Z$ let
\begin{gather*}
 F_{\beta,z}(x,p)=\bigl(x+\beta+s\,(z+A_\beta(x,p,z)),\ p+B_\beta(x,p,z)\bigr),\\
 A_\beta=a_\beta(x)+\tfrac12c_\beta p^2+e_{1,\beta},\qquad B_\beta=e_{2,\beta},
\end{gather*}
be a family of exact area preserving maps of\/ $\T\times[-R,R]$, where $c_*\le|c_\beta|\le
C_*$, $\|a_\beta\|_{C^{k_{\mathrm F}}}\le C_a$, $\sup|a_\beta|\le Z-4$, the functions $e_{i,\beta}$ are
of class $C^{k_{\mathrm F}}$ on\/ $\Omega=\R\times[-R,R]\times[-Z,Z]$ and of period one in $x$, and for
$\beta,\beta'\in\mathcal B$
\[
 |c_\beta-c_{\beta'}|+\|a_\beta-a_{\beta'}\|_{C^{k_{\mathrm F}-1}}\le C_a\,\frac{|\beta-\beta'|}{w},
 \qquad
 \|(e_{1,\beta}-e_{1,\beta'},e_{2,\beta}-e_{2,\beta'})\|_{C^{k_{\mathrm F}-1}(\Omega)}\le
 \epsilon_F\,\frac{|\beta-\beta'|}{w},
\]
where $\epsilon_F\ge\sup_\beta\|(e_{1,\beta},e_{2,\beta})\|_{C^{k_{\mathrm F}}(\Omega)}$. If\/
$\epsilon_F\le\epsilon_0$, then for every $\beta\in\mathcal B$ there are a number
$z(\beta)\in(-Z,Z)$ and functions $u_\beta,v_\beta$ of class $C^{k_{\mathrm F}'}$ on $\T$ with the
following properties, where $X_\beta=\theta+s\,u_\beta$ and
$K_\beta=(X_\beta,v_\beta)$.
\begin{enumerate}[label=\textup{(\alph*)},leftmargin=*]
\item $F_{\beta,z(\beta)}\circ K_\beta=K_\beta(\cdot+\beta)$ and\/ $\langle u_\beta\rangle=0$.
\item $|u_\beta-\Delta^{-1}(a_\beta-\langle a_\beta\rangle)|_{k_{\mathrm F}'}+|v_\beta|_{k_{\mathrm F}'}
+|z(\beta)+\langle a_\beta\rangle|\le\eta$, where $\Delta$ is the difference operator of
$\beta$.
\item \emph{The mean twist vanishes:} the function
\[
 S_\beta=\frac{\partial_pA_\beta(K_\beta,z(\beta))}{X_\beta'\,X_\beta'(\cdot+\beta)}
\]
satisfies $\langle S_\beta\rangle=0$ and\/ $|S_\beta|_{k_{\mathrm F}'-1}\le C_F\eta$. In the
coordinates $x=X_\beta(\theta)$, $p=v_\beta(\theta)+r/X_\beta'(\theta)$, in which the area
form is $dr\wedge d\theta$, the map $F_{\beta,z(\beta)}$ is
$(\theta,r)\mapsto\bigl(\theta+\beta+s\,(S_\beta(\theta)r+r^2\Theta),\ r+r^2\Theta_2\bigr)$
for $|r|\le1$, with $|\Theta|+|\Theta_2|\le C_F$.
\item \emph{Lipschitz dependence on the frequency.} For $\beta,\beta'\in\mathcal B$,
\[
 |z(\beta)-z(\beta')|+|u_\beta-u_{\beta'}|_{532}+|v_\beta-v_{\beta'}|_{532}
 \le C_F\,\frac{|\beta-\beta'|}{w} ;
\]
in particular $\sup_{\mathcal B}|z|+w\operatorname{Lip}_{\mathcal B}(z)\le Z+C_F$.
\end{enumerate}
The numbers $\eta_1$, $C_F$, $s_0$, $\epsilon_0$ do not depend on $s$, on $w$, or on
$\mathcal B$. The auxiliary translation of the iteration vanishes for the limit circle.
\end{theorem}

\begin{proof}
For every $\beta$ we use the setting \textup{(F)} with $k=k_{\mathrm F}$, $a=a_\beta$, $c=c_\beta$,
$e_i=e_{i,\beta}$, and $\epsilon=\|(e_{1,\beta},e_{2,\beta})\|_{C^{k_{\mathrm F}}}\le\epsilon_F$; its
constants of the data are $k_{\mathrm F}$ and the constants of the theorem. Since
$\sigma+\frac52\cdot540+26=1386$ and $\sigma+540-9=541$, Proposition~\ref{prop:km-iteration}
applies with $\mu=540$. Let $C_2=2(C_0+Z+1)$, where $C_0=6\gamma^{-1}C_a$; by
Lemma~\ref{lem:km-cohom}, $|U^{\mathrm{mod}}_\beta|_{k_{\mathrm F}'}\le C_0+Z$ for every $\beta$. Let
$\eta_s$ be the number of Lemma~\ref{lem:km-stab} for this $C_2$, and
$\eta_1=\frac14\eta_s$. For $\eta\le\eta_1$ let $s_0$ and $\epsilon_0$ be the minima of
the numbers of Proposition~\ref{prop:km-iteration} for $\eta$, of $s_*$,
$1/(4(C_0+2))$, respectively of $\epsilon_*$, and of $\eta$.

(a), (b) For $\beta\in\mathcal B$ the proposition gives
$U_\beta=(u_\beta,v_\beta,z(\beta),0)$ with $R(U_\beta)=0$, $m(U_\beta)=0$,
$\langle u_\beta\rangle=0$ and $|U_\beta-U^{\mathrm{mod}}_\beta|_{k_{\mathrm F}'}\le\eta$; by
\eqref{eq:km-residual} this is (a) and (b). The auxiliary translation is zero by
Lemma~\ref{lem:km-lambda}, which uses only the exactness of $F_{\beta,z(\beta)}$. Since
$|z(\beta)+\langle a_\beta\rangle|\le\eta\le1$ and $|\langle a_\beta\rangle|\le Z-4$,
$z(\beta)\in(-Z,Z)$.

(c) The condition $m(U_\beta)=0$ is $\langle S_\beta\rangle=0$. Since
$S_\beta=(c_\beta v_\beta+\partial_pe_{1,\beta}(K_\beta,z(\beta)))/(X_\beta'X_\beta'
(\cdot+\beta))$, Lemma~\ref{lem:km-tame} gives
$|S_\beta|_{k_{\mathrm F}'-1}\le C(|v_\beta|_{k_{\mathrm F}'-1}+\epsilon_F)\le C\eta$. The normal form is
Lemma~\ref{lem:km-coord}, with $|U_\beta|_3\le C_2$.

(d) By Lemma~\ref{lem:km-cohom} and the hypotheses, for $\beta,\beta'\in\mathcal B$
\[
 |U^{\mathrm{mod}}_\beta-U^{\mathrm{mod}}_{\beta'}|_{10}
 \le2\gamma^{-2}|\beta-\beta'|\,|a_\beta|_{17}+2\gamma^{-1}|a_\beta-a_{\beta'}|_{14}
 +|a_\beta-a_{\beta'}|_0\le C_9\,\frac{|\beta-\beta'|}{w},
\]
with $C_9$ depending only on the constants of the data. Let $c_0=\eta_s/(2C_9)$.

If\/ $|\beta-\beta'|>c_0w$, then
$|U_\beta-U_{\beta'}|_{532}\le C_2\le(C_2/c_0)|\beta-\beta'|/w$, since
$|U_\beta|_{k_{\mathrm F}'}\le C_0+Z+\eta\le\frac12C_2$.

Let\/ $|\beta-\beta'|\le c_0w$. Then
$|U_\beta-U_{\beta'}|_{10}\le2\eta+C_9c_0\le\eta_s$, and $|U_\beta|_{541}+
|U_{\beta'}|_{541}\le C_2$. We regard $\widetilde U=U_{\beta'}$ as an unknown for the data
of $\beta$, and denote by $R_\beta$, $m_\beta$ the residual and the mean of the twist
computed with $A_\beta$, $B_\beta$ and the translation by $\beta$. The curve
$\widetilde K=K_{\beta'}$ does not depend on the data. Since $R_{\beta'}(\widetilde U)=0$
and $m_{\beta'}(\widetilde U)=0$,
\begin{gather*}
 R_\beta(\widetilde U)=\begin{pmatrix}(A_\beta-A_{\beta'})(\widetilde K,z(\beta'))
 +u_{\beta'}(\cdot+\beta')-u_{\beta'}(\cdot+\beta)\\
 (B_\beta-B_{\beta'})(\widetilde K,z(\beta'))+v_{\beta'}(\cdot+\beta')
 -v_{\beta'}(\cdot+\beta)\end{pmatrix},\\
 m_\beta(\widetilde U)=\Bigl\langle\frac{(\partial_pA_\beta-\partial_pA_{\beta'})
 (\widetilde K,z(\beta'))}{X_{\beta'}'X_{\beta'}'(\cdot+\beta)}\Bigr\rangle\\
 +\Bigl\langle\partial_pA_{\beta'}(\widetilde K,z(\beta'))\,\Bigl(\frac1{X_{\beta'}'
 X_{\beta'}'(\cdot+\beta)}-\frac1{X_{\beta'}'X_{\beta'}'(\cdot+\beta')}\Bigr)\Bigr\rangle .
\end{gather*}
By the hypotheses,
$\|A_\beta-A_{\beta'}\|_{C^{k_{\mathrm F}-1}(\Omega)}+\|B_\beta-B_{\beta'}\|_{C^{k_{\mathrm F}-1}
(\Omega)}\le C|\beta-\beta'|/w$, and the translates differ by at most
$|U_{\beta'}|_{541}|\beta-\beta'|\le C_2|\beta-\beta'|$ in $C^{540}$; also
$|X'_{\beta'}(\cdot+\beta)-X'_{\beta'}(\cdot+\beta')|\le s|u_{\beta'}|_2|\beta-\beta'|$.
Since $w\le1$, Lemma~\ref{lem:km-tame} gives
$|R_\beta(\widetilde U)|_{540}+|m_\beta(\widetilde U)|\le C|\beta-\beta'|/w$.
Lemma~\ref{lem:km-stab} with $j=532$ \textup{(}so $j+9=541$, $j+10\le k_{\mathrm F}$\textup{)} gives
$|U_{\beta'}-U_\beta|_{532}\le C|\beta-\beta'|/w$. The number $|z(\beta)-z(\beta')|$ is
part of\/ $|U_{\beta'}-U_\beta|_{532}$. This proves (d) with $C_F$ the largest of the
constants obtained; the bound for $\sup|z|$ follows from (b).
\end{proof}

The weight $w$ enters only through the hypotheses: the Lipschitz constants of the data are
of order $1/w$, and so are those of the solution. No estimate of the proof divides by $w$
or by $s$; see Remark~\ref{rem:km-no-s}. In particular, for $w=s^{3/4}$ the correction
$s\,z(\beta)$ of the frequency satisfies $|s\,z|\le Cs$ and
$\operatorname{Lip}_{\mathcal B}(s\,z)\le Cs^{1/4}$.

\begin{remark}[what the following sections use]\label{rem:km-use}
\begin{enumerate}[label=\textup{(\arabic*)},leftmargin=*]
\item The orders are those of the table at the beginning of the section: the number
$k_{\mathrm K}$ of Theorem~\ref{thm:ring-kam} is $137=k_1+1$; the fold variant needs maps
of class $C^{k_{\mathrm F}}$, $k_{\mathrm F}=1386$, in $(x,p,z)$, with Lipschitz dependence on the frequency
in $C^{k_{\mathrm F}-1}$, and gives circles of class $C^{k_{\mathrm F}'}$, $k_{\mathrm F}'=541\ge k_{\mathrm K}+400$,
with twist coefficient $S_\beta$ of class $C^{540}$.
\item Theorems~\ref{thm:km-regular} and~\ref{thm:km-fold} are proved by one iteration
scheme, Proposition~\ref{prop:km-iteration}, with $\mu=40$ and $\mu=540$; the uniqueness and
the Lipschitz estimates come from Lemma~\ref{lem:km-stab}.
\item Uniformities: in Theorem~\ref{thm:km-family} the number $\epsilon$ does not depend on
the length of the interval of the centres nor on $\varpi$ beyond the bounds for $\varpi'$;
in Theorem~\ref{thm:ring-kam} the number $\varepsilon_{\mathrm K}$ does not depend on the
step $d$; in Theorem~\ref{thm:km-fold} no constant depends on $s$ or on $w$. All Lipschitz
constants are over all pairs of points of the sets of frequencies or centres, including
the pairs separated by gaps.
\item Exactness is a hypothesis of all the theorems. It is used to show that the auxiliary
translation vanishes (Lemma~\ref{lem:km-lambda}) and to pass from an invariant circle of a
power of the step to an invariant circle of the step itself
(Lemma~\ref{lem:km-power}, with the hypothesis \textup{(ii)} checked by
Lemma~\ref{lem:km-graph}).
\item Lemma~\ref{lem:km-coord} identifies $S$ as the twist across the circle in area
preserving coordinates; at a fold this twist has zero mean by Theorem~\ref{thm:km-fold}(c).
\end{enumerate}
\end{remark}
}{}
\IfFileExists{sections/41-fold-chart.tex}{\section{The chart of a fold}\label{sec:fold-chart}

At a fold point the twist of an edge vanishes, and the twist charts of
Section~\ref{sec:dyn-edges} are available only at a distance from the fold point. In this
section one chart is constructed over a strip of a fixed width around the fold point: a
reduced chart of the regular domain together with a normally hyperbolic invariant graph,
coordinates on it and strong fibres, with all the properties of a twist chart except the
lower bound for the twist (Proposition~\ref{prop:fc-chart}). Near the ends of the strip
this chart is a twist chart which has common anchors with the stations of the edge
(Proposition~\ref{prop:fc-ends}). Near the fold point, in area-preserving coordinates which
keep the angle of the graph, the return map has a normal form whose twist vanishes at the
fold point (Proposition~\ref{prop:fc-centre}). The construction uses two accuracies. On the
whole strip the error is the \emph{wide error}, which is known before the last corrections
of the perturbation are chosen; near the fold point also the harmonics of the final
representative are removed, and the error tends to zero when the sector is narrowed and the
amplitude decreases. The two estimates hold on one and the same graph.

\subsection{Setting}\label{ss:fc-setting}
We fix $n\ge3$, the objects of Theorem~\ref{thm:prep-three} for $n=3$ or of
Theorem~\ref{thm:prep-higher} for $n\ge4$, a route $\mathfrak r$ with its regular domain
$\Reg$, an edge segment $(\Pi,\seg)$ of the route and a fold point $p_f$ of\/ $\seg$ on the
level $E_*$. By Theorem~\ref{thm:routes}(c) the vectors which are resonant at $p_f$ are
those of\/ $\Gamma_\Pi$, and the fold frequency at $E_*$ is irrational for every clock
chart adapted to\/ $\Pi$. We fix such a clock chart $M$ near $p_f$ and use the notation of
Sections~\ref{ss:level-function} and~\ref{ss:edge-field}: the strong angles
$\psi\in\T^l$, the weak angle $y$ and the clock $t$, with the conjugate actions $I\in\R^l$
(the strong actions) and $J$ (the weak action). Thus $J$ is the action denoted by $u$ in
Section~\ref{sec:edges}, and $I$ the actions denoted by $v$. The regular domain
$\Reg=\Reg_{F,E}$ is defined in Section~\ref{ss:dyn-level} for $E\in\cI$; in this section
it is used also for the energies of the interval\/ $\cI^+\supset\cI_{3d}$ defined at the end
of this subsection, and it is defined for them by the same formula. The properties stated
in Section~\ref{ss:dyn-level} hold for these energies as well: that $\Reg$ is a
hypersurface on which the vector field is tangent and has no zeros holds for all energies
when the amplitude is small, because $\nabla H\ne0$ on $\overline{\mathcal U^\varrho}$, and
the part of the continued route near the fold point lies in $\mathcal U^\varrho$ by
Lemma~\ref{lem:fc-widths}(a)(i) below, since $\cI^+\subset\cI_0'$. We write
$\mathfrak h(I,J,E)=h((I,J),E)$ for the level function; the letter $h$ will denote a width.
By Lemma~\ref{lem:edge} the edge of\/ $\Pi$ on the level $E$ is the curve
$\{I=I_*(J,E)\}$, so that $\mathfrak h_I(I_*(J,E),J,E)=0$, and
$\Omega(J,E)=\mathfrak h_J(I_*(J,E),J,E)$ is its weak frequency. We write $p_e(J,E)$ for the
point of the level $E$ with the coordinates $(I_*(J,E),J)$ and
$\mathsf K(J,E)=\mathfrak h_{II}(I_*(J,E),J,E)$ for the strong matrix. By
Lemma~\ref{lem:edge-fold}\,(b),\,(d) there are analytic functions $J_f(E)$, $\omega(E)$, $c(E)$ near
$E_*$ such that
\begin{equation}\label{eq:fc-fold}
\begin{gathered}
 \partial_J\Omega(J_f(E),E)=0,\qquad \omega(E)=\Omega(J_f(E),E),\\
 c(E)=\partial_J^2\Omega(J_f(E),E)\ne0,\qquad \omega'(E)\ne0 .
\end{gathered}
\end{equation}

\emph{The perturbation.} As in \eqref{eq:prep-lambda}, $F=\lambda B$ with
$B=B_*+(B-B_*)$, where $B_*$ is the final representative. For $n=3$ we put $\vartheta=1$,
$d=\sqrt\lambda$, and call\/ $B_{\mathrm d}=\mathsf P$ \textup{(}see
\eqref{eq:three-P}\textup{)}
the \emph{design part}; then $B_*-B_{\mathrm d}=\mathsf W$. For $n\ge4$ we have
$d=\sqrt{\lambda\vartheta}$, the design part is $B_{\mathrm d}=V_0+\vartheta V_1$, and
$B_*-B_{\mathrm d}=\vartheta(V_2-V_1)+B_1$. The accuracy of step \ref{VI4} of
Theorem~\ref{thm:prep-higher} is denoted by $\xi_{\mathrm a}$ in this section, because the
letter $\xi$ is used below for a rescaled energy. We put
\begin{equation}\label{eq:fc-sizes}
 \bar d=\frac d\vartheta,\qquad
 \xi_{\mathrm c}=\frac{\|B_*-B_{\mathrm d}\|_{C^{k_0}(\T^n\times\overline
 D)}}{\vartheta},\qquad
 \eta=\frac{\|B-B_*\|_{C^{k_0}(\T^n\times\overline D)}}{\vartheta} ,
\end{equation}
where $k_0$ is the order of the real norms. By \eqref{eq:real-norms}, \eqref{eq:prep-real}
and the proof of Theorem~\ref{thm:prep-higher},
$\xi_{\mathrm c}\le C_{k_0,\sigma}\|\mathsf W\|$ and
$\eta\le C_{k_0,\sigma}\|B_*\|\,\|w-w_*\|$ for $n=3$, while
$\xi_{\mathrm c}<\frac12\xi_{\mathrm a}$ and
$\eta\le C_{k_0,\sigma}\|B_*\|\,\|w-w_*\|/\vartheta<\frac14\xi_{\mathrm a}$ for $n\ge4$.
Thus $\xi_{\mathrm c}$ is made small by the choice of the corrections \textup{(}step
\ref{VI3}\textup{)}, respectively of the accuracy \textup{(}step \ref{VI4}\textup{)}, $\eta$
tends to zero when the sector is narrowed, and $\bar d$ tends to zero when the amplitude
tends to zero after all the other choices. We fix the order
\begin{equation}\label{eq:fc-r}
 r=\max(k_{\mathrm K},k_{\mathrm F})+12,\qquad\text{and assume}\quad k_0\ge r+9 ,
\end{equation}
where $k_{\mathrm K}$ is the integer of Theorem~\ref{thm:ring-kam} and $k_{\mathrm F}$ the
order of smoothness required by Theorem~\ref{thm:km-fold}; see
Remark~\ref{rem:fc-O1}.

The \emph{design data} are the objects \ref{I3}--\ref{IV3} for $n=3$, and
\ref{I4}--\ref{V4} together with the radius $\rho_{\mathrm n}$ for $n\ge4$. A constant which
is said to depend on the design data may depend also on the route, the fold point, the
chart, the order $r$ and the widths $\rho_\psi,\rho_P$ fixed in Lemma~\ref{lem:fc-average};
it does not depend on the choices made after the design data, nor on $d$.

\emph{Lists of harmonics.} For $k\in\Z^n$ let $(\kappa_\psi,\kappa_y,\kappa_t)$ be its
coordinates in the basis of the rows of $M$, and
\[
 \delta_k(J,E)=\kappa_y\,\Omega(J,E)+\kappa_t ;
\]
at the point $p_e(J,E)$ the harmonic $e^{2\pi ik\cdot\theta}$ rotates with this frequency,
and $\delta_k\equiv0$ if and only if $k\in\Gamma_\Pi$. Let\/ $\mathsf S_{\mathrm d}$ be the
set of the wave vectors of the harmonics of the design part whose coefficients do not vanish
identically near the points $p_e(J,E)$ considered below: for $n=3$ this is the spectrum
of\/ $\mathsf P$, and for $n\ge4$ it consists of the spectrum of $V_0$ and of vectors of\/
$\Gamma_\Pi$, by Lemma~\ref{lem:higher-V1}(a) and Lemma~\ref{lem:fc-widths}(a)(iv) below.
Let\/ $\mathsf S_*$ be the union of\/ $\mathsf S_{\mathrm d}$ and of the spectrum of $B_*$.
The \emph{wide list} and the \emph{remaining list} are
\[
 \mathsf S_{\mathrm w}=\mathsf S_{\mathrm d}\setminus\Gamma_\Pi,\qquad
 \mathsf S_{\mathrm f}=\mathsf S_*\setminus\bigl(\Gamma_\Pi\cup\mathsf S_{\mathrm w}\bigr);
\]
for $n\ge4$ the wide list is the spectrum of $V_0$ without the zero vector. The \emph{full
list} is\/ $\mathsf S_*\setminus\Gamma_\Pi=\mathsf S_{\mathrm w}\cup\mathsf S_{\mathrm f}$.

\emph{Coefficients and strong potentials.} For $z=(I,J)$ let $p(z,E)$ be the point of the
level $E$ with the coordinate $z$, and
\[
 b_k(z,E)=\frac{\widehat B_*(k,p(z,E))}{\nu(z,E)},\qquad
 b^{\mathrm d}_k(z,E)=\frac{\widehat B_{\mathrm d}(k,p(z,E))}{\nu(z,E)} ,
\]
so that\/ $\mathsf r_EB_*=\sum_{k\in\mathsf S_*}b_k\,e_k$ with
$e_k=e^{2\pi i(\kappa_\psi\cdot\psi+\kappa_yy+\kappa_tt)}$, and similarly for $B_{\mathrm d}$.
The \emph{strong potentials} are
\begin{equation}\label{eq:fc-V}
 V(\psi;J,E)=\frac1\vartheta\sum_{k\in\mathsf S_*\cap\Gamma_\Pi}
 b_k\bigl(I_*(J,E),J,E\bigr)\,e^{2\pi i\kappa_\psi\cdot\psi},
\end{equation}
and $V^{\mathrm d}$, defined in the same way with $b^{\mathrm d}_k$. They include the
harmonic with $k=0$. Up to this function of $(J,E)$, $V^{\mathrm d}(\cdot\,;J,E)$ is the
strong potential \eqref{eq:strong-potential} at $p_e(J,E)$: for $n=3$ it is
\eqref{eq:three-Vs}, and for $n\ge4$ it is the function of
Proposition~\ref{prop:higher-edges}(a). By Propositions~\ref{prop:three-edges}
and~\ref{prop:higher-edges}(a) the strong system $(\mathsf K(J,E),V^{\mathrm d}(\cdot\,;J,E))$
has a saddle $\psi^{\mathrm d}_\circ(J,E)$ in the sense of Section~\ref{sec:edge-potentials},
which depends smoothly on $(J,E)$. In the variables $\zeta=(x,P)$, $x=\psi-\psi_\circ$, of
Theorem~\ref{thm:hyp}, with $\dot x=\partial_P$, $\dot P=-\partial_x$, the linearization of
this strong system at the saddle is the operator
\begin{equation}\label{eq:fc-L0}
 L(J,E)=\mathbb J\,\diag\bigl(\partial^2_\psi V^{\mathrm d}(\psi^{\mathrm d}_\circ;J,E),\
 \mathsf K(J,E)\bigr),\qquad L_0=L(J_f(E_*),E_*) ,
\end{equation}
which is hyperbolic, because the saddle operator $-\mathsf K\,\partial^2_\psi V^{\mathrm d}$
has no eigenvalues on $(-\infty,0]$. Let $\mu_L>0$, $M_L\ge1$ be numbers for which
\ref{N1} holds for the restrictions of $L_0$ to its stable and unstable subspaces with
suitable norms, as in Step~2 of the proof of Theorem~\ref{thm:hyp}, and let
$\epsilon^0_1$ be the number of Theorem~\ref{thm:hyp} for $q'=l$, the order $r$ and $L_0$.

\begin{lemma}[the widths]\label{lem:fc-widths}
\begin{enumerate}[label=\textup{(\alph*)},leftmargin=*]
\item There are positive numbers $H_0$, $c_*$, $c_{\mathrm w}$, $\mathsf t_+$, $C_{\mathrm w}$
and an interval\/ $\cI_0'$ containing $E_*$ in its interior, depending only on the design
data, such that for $E\in\cI_0'$ and\/ $|J-J_f(E)|\le6H_0$:
\begin{enumerate}[label=\textup{(\roman*)},leftmargin=*]
\item the point $p_e(J,E)$ lies on the continued arc $\hat\seg(E)$ and in the domain of the
chart, and for $|I-I_*(J,E)|\le C_{\mathrm w}^{-1}$ the points $p((I,J),E)$ lie in the set of
actions which defines the regular domain $\Reg$ \textup{(}Section~\ref{ss:dyn-level}\textup{)},
at a distance at least $C_{\mathrm w}^{-1}$ from its boundary;
\item $c_*\le|\partial^2_J\Omega(J,E)|$ and\/ $|\partial_J\Omega(J,E)|\le\mathsf t_+-1$; in
particular $|\partial_J\Omega(J,E)|\ge c_*\,|J-J_f(E)|$;
\item $|\delta_k(J,E)|\ge2c_{\mathrm w}$ for every $k\in\mathsf S_{\mathrm w}$;
\item for $n\ge4$ the points $p((I,J),E)$ with\/ $|I-I_*(J,E)|\le C_{\mathrm w}^{-1}$ lie in
the tube\/ $\mathsf T'$ of the segment of Section~\ref{ss:higher-V1} and outside the balls of
radius $2\rho_{\mathrm n}$ around the nodes;
\item the saddle $\psi^{\mathrm d}_\circ(J,E)$ is defined, its derivatives of orders at most
$r+8$ are bounded by $C_{\mathrm w}$, and\/
$\|L(J,E)-L_0\|\le C_{\mathrm w}(|J-J_f(E_*)|+|E-E_*|)$.
\end{enumerate}
\item For every finite set\/ $\mathsf S\subset\Z^n\setminus\Gamma_\Pi$ there are
$h_{\mathsf S}>0$, $c_{\mathsf S}>0$ and an interval\/ $\cI_{\mathsf S}$ containing $E_*$ in
its interior such that\/ $|\delta_k(J,E)|\ge2c_{\mathsf S}$ for $k\in\mathsf S$,
$E\in\cI_{\mathsf S}$ and\/ $|J-J_f(E)|\le6h_{\mathsf S}$.
\end{enumerate}
\end{lemma}

\begin{proof}
(a) The fold point is an interior point of the arc, it is not a node, and for $n\ge4$ it
lies outside the balls of radius $3\rho_{\mathrm n}$ around the nodes \textup{(}item
\textup{(iii)} of the step \ref{IV4} in Section~\ref{ss:higher-turns}\textup{)}; the arcs are continued to the levels close to
$E_*$ by Proposition~\ref{prop:continuation}, and the continued routes lie in the set of
actions which defines $\Reg$ \textup{(}Section~\ref{ss:dyn-level}\textup{)}. Since
$c(E_*)\ne0$, (i), (ii), (iv) hold on a neighbourhood of $(J_f(E_*),E_*)$. The functions
$\delta_k$, $k\in\mathsf S_{\mathrm w}$, are finitely many continuous functions which do
not vanish at $(J_f(E_*),E_*)$, because the vectors resonant at $p_f$ belong to\/
$\Gamma_\Pi$ and\/ $\mathsf S_{\mathrm w}\cap\Gamma_\Pi=\varnothing$; this gives (iii). The
saddles form a smooth family on a compact neighbourhood, which gives (v). (b) Let
$k\in\mathsf S$. If $\kappa_y=0$, then $\kappa_t\ne0$ and $|\delta_k|=|\kappa_t|\ge1$.
Otherwise $\delta_k(J_f(E_*),E_*)=\kappa_y\,\omega(E_*)+\kappa_t\ne0$, because
$\omega(E_*)$ is irrational. The set\/ $\mathsf S$ is finite.
\end{proof}

\emph{The choice of the widths.} The \emph{wide width} $H\in(0,H_0]$ is chosen after the
design data, with
\begin{equation}\label{eq:fc-H}
 7\,C_{\mathrm w}H\le\epsilon^0_1 ;
\end{equation}
here $C_{\mathrm w}$ is the final value of this constant, fixed in
Lemma~\ref{lem:fc-average} below; it depends only on the design data and not on $H$, so
\eqref{eq:fc-H} is an upper bound for $H$. The \emph{fold strip} is the set $|J-J_f(E)|\le4H$, the \emph{cuts} are the points
$J=J_f(E)\pm H$ \textup{(}Figure~\ref{fig:fold-widths}\textup{)}. After the final representative is known we apply (b) to\/
$\mathsf S=\mathsf S_{\mathrm f}$ and choose the \emph{inner width} $h$ with
$0<h\le h_{\mathsf S_{\mathrm f}}$ and $7h\le H$; we put $c_h=c_{\mathsf S_{\mathrm f}}$. The
\emph{inner strip} is $|J-J_f(E)|\le h$. Let\/
$\cI^+=\cI_0'\cap\cI_{\mathsf S_{\mathrm f}}$. The interval $\cI$ of energies, chosen in the
last step of the preparation, is taken in\/ $\cI^+$, and the amplitude is taken so small
that the closed $3d$-neighbourhood\/ $\cI_{3d}$ of\/ $\cI$ lies in\/ $\cI^+$; $\cI_{2d}$ is the
closed $2d$-neighbourhood of\/ $\cI$. We fix a
smooth function $\chi:\R\to[0,1]$ with $\chi=1$ on $[-4,4]$ and $\chi=0$ outside $[-5,5]$.
A constant which depends on $h$ and on the final representative, but not on $\eta$ and $d$,
is denoted by $C_h$; its value may change from line to line, and we always assume
$C_h\ge C_{\mathrm w}$. The only exception is the constant $\bar C_h$ of the wide error
\eqref{eq:fc-xiw}, which is one fixed number \textup{(}see after
Lemma~\ref{lem:fc-average}\textup{)}.

\subsection{The wide edge chart}\label{ss:fc-wide}
The edge chart of Lemma~\ref{lem:edge-chart} linearizes the critical branch at one point,
which is adequate on an interval of the length of a few units $d$. On the fold strip we use
the following change, in which the whole critical branch and a branch of saddles are
straightened. The energy is fixed and omitted from the notation.

\begin{lemma}[the wide edge chart]\label{lem:fc-wide}
Let $\psi_\circ(J)$ be a function of class $C^{r+7}$ on\/ $|J-J_f|<6H_0$ with values in
$\R^l$, let $\psi_*\in\R^l$, $d>0$, and put $I_f=I_*(J_f)$. On a lift of the strong angles
consider the variables
\begin{equation}\label{eq:fc-wide}
 j=\frac{J-J_f}d,\quad P=\frac{I-I_*(J)}d,\quad x=\psi-\psi_\circ(J),\quad
 Y=y+\partial_JI_*(J)\cdot(\psi-\psi_*)-d\,P\cdot\partial_J\psi_\circ(J).
\end{equation}
\begin{enumerate}[label=\textup{(\alph*)},leftmargin=*]
\item The change is a diffeomorphism, with the inverse $J=J_f+dj$, $I=I_*(J)+dP$,
$\psi=x+\psi_\circ(J)$,
$y=Y-\partial_JI_*(J)\cdot(x+\psi_\circ(J)-\psi_*)+d\,P\cdot\partial_J\psi_\circ(J)$, and
\begin{equation}\label{eq:fc-wide-form}
 J\,dy+I\cdot d\psi=d\cdot\bigl(j\,dY+P\cdot dx\bigr)+J_f\,dy+I_f\cdot d\psi+dR_{\mathrm w},
\end{equation}
\[
 R_{\mathrm w}=\bigl(I_*(J)-I_f\bigr)\cdot(\psi-\psi_*)
 -(J-J_f)\,\bigl(\partial_JI_*(J)\cdot(\psi-\psi_*)-(I-I_*(J))\cdot\partial_J\psi_\circ(J)\bigr).
\]
Here and below, in the formulas which contain both the unit $d$ and differentials, the
product of the number $d$ with a form in brackets is written with a dot, as
$d\cdot(j\,dY+P\cdot dx)$; without the dot, as in $dR_{\mathrm w}$, the letter $d$ is the
exterior derivative.
\item Let\/ $\mathsf h_e(J)=\mathfrak h(I_*(J),J)$ and
$\mathsf h_0(j)=\bigl(\mathsf h_e(J_f+dj)-\mathsf h_e(J_f)\bigr)/d^2$. Then, with
$J=J_f+dj$,
\begin{gather}
 \frac{\mathfrak h(I,J)-\mathfrak h(I_f,J_f)}{d^2}
 =\mathsf h_0(j)+\tfrac12\,P\cdot\mathsf K(J)P+d\,T(J,P),\label{eq:fc-kinetic}\\
 T(J,P)=\int_0^1\tfrac12(1-\tau)^2\,\mathfrak h_{III}\bigl(I_*(J)+\tau dP,J\bigr)[P,P,P]\,
 d\tau ,\notag
\end{gather}
and there is no term which is linear in $P$. Moreover\/ $\mathsf h_e'=\Omega$, so that
\[
 \mathsf h_0'(j)=\frac{\Omega(J)}d,\qquad\mathsf h_0''(j)=\partial_J\Omega(J),\qquad
 \mathsf h_0'''(j)=d\,\partial^2_J\Omega(J) .
\]
\end{enumerate}
\end{lemma}

\begin{proof}
(a) The formulas for the inverse are obtained by solving \eqref{eq:fc-wide} successively for
$J$, $I$, $\psi$ and $y$. We write the computation in the unscaled increments
$\Delta J=J-J_f=d\,j$ and $\Delta I=I-I_*(J)=d\,P$. Let
$\Phi=\partial_JI_*(J)\cdot(\psi-\psi_*)-\Delta I\cdot\partial_J\psi_\circ(J)$, so that
$Y=y+\Phi$. Since $I=I_*(J)+\Delta I$ and $d\psi=dx+\partial_J\psi_\circ\,dJ$,
\begin{align*}
 I\cdot d\psi&=d\bigl(I_*(J)\cdot(\psi-\psi_*)\bigr)-(\psi-\psi_*)\cdot\partial_JI_*\,dJ
 +\Delta I\cdot dx+\Delta I\cdot\partial_J\psi_\circ\,dJ\\
 &=d\bigl(I_*(J)\cdot(\psi-\psi_*)\bigr)-\Phi\,dJ+\Delta I\cdot dx .
\end{align*}
Moreover $J\,dy-\Phi\,dJ=J\,dY-d(J\Phi)$ and $J\,dY=\Delta J\,dY+J_f\,dy+d(J_f\Phi)$,
because $J_f$ is a constant. Adding these identities, writing
$I_*(J)\cdot(\psi-\psi_*)=I_f\cdot(\psi-\psi_*)+(I_*(J)-I_f)\cdot(\psi-\psi_*)$ and using
$\Delta J\,dY+\Delta I\cdot dx=d\cdot(j\,dY+P\cdot dx)$ we obtain \eqref{eq:fc-wide-form},
with $R_{\mathrm w}=(I_*(J)-I_f)\cdot(\psi-\psi_*)-\Delta J\,\Phi$.

(b) For fixed $J$, Taylor's formula with the integral remainder of order three at
$I_*(J)$, where $\mathfrak h_I=0$, gives
$\mathfrak h(I_*(J)+dP,J)=\mathsf h_e(J)+\frac{d^2}2P\cdot\mathsf K(J)P+d^3T(J,P)$. Dividing
by $d^2$ and subtracting $\mathfrak h(I_f,J_f)/d^2=\mathsf h_e(J_f)/d^2$ we get
\eqref{eq:fc-kinetic}. Finally
$\mathsf h_e'=\mathfrak h_J+\mathfrak h_I\cdot\partial_JI_*=\mathfrak h_J=\Omega$ on the
edge.
\end{proof}

In contrast with \eqref{eq:edge-form}, the
form \eqref{eq:fc-wide-form} contains the exact term $dR_{\mathrm w}$; it is defined on the
lift, and this suffices, because the strong angles will be considered on a bounded set of
the lift.

A function $u$ of the variables $(s,Y,j,x,P)$ and of the energy $E$, defined for
$|J-J_f(E)|<5H$, is called \emph{slow}, of order $k$ with the bound $A$, if
\[
 u(s,Y,j,x,P;E)=\tilde u\bigl(s,Y,J_f(E)+dj,x,P,E\bigr),\qquad
 \sup_s\bigl\|\tilde u(s,\cdot)\bigr\|_{C^k(Y,J,x,P,E)}\le A ,
\]
for a function $\tilde u$ of class $C^k$ in $(Y,J,x,P,E)$ whose derivatives are continuous in
all the variables; $\tilde u$ may depend on $d$ and $\lambda$, the bound $A$ does not. For a
fixed $E_0$ we use the rescaled energy
\[
 \xi=\frac{E-E_0}d .
\]
For a slow function, $\partial_ju=d\,\partial_J\tilde u$ and
$\partial_\xi u=d\,(\partial_E\tilde u+J_f'(E)\,\partial_J\tilde u)$ at fixed $(s,Y,j,x,P)$:
every derivative with respect to $j$ or $\xi$ carries the factor $d$. In particular the
norm of $u$ in $C^k(Y,j,x,P,\xi)$ is at most $C_kA$, with $C_k$ depending on $k$ and on
bounds for the derivatives of $J_f$ of orders at most $k$.
The norms with respect to $\xi$ are taken over $|\xi|\le2$, unless another range is
indicated, and do not depend on $E_0$. The bounds of the slow functions which are stated
below hold for every $E\in\cI^+$, hence also for the energies $E_0+d\xi$ with $E_0\in\cI$
and\/ $|\xi|\le3$, which occur in Lemma~\ref{lem:fc-normal}; accordingly the bound
\eqref{eq:fc-xiw} below is stated with the norms over $|\xi|\le3$.

\subsection{Two accuracies}\label{ss:fc-average}
The harmonics are removed by the Lie transform of Lemma~\ref{lem:homological}, with
denominators which depend on the actions; with frozen denominators
\textup{(}Lemma~\ref{lem:frozen}\textup{)} the change of the frequency along the strip would
be multiplied by the large velocity of the weak angle. The harmonics of the remaining list
are removed only on a neighbourhood of the inner strip, by means of the cut-off $\chi$. We
first record that Lemma~\ref{lem:homological} admits such cut-off coefficients.

\begin{lemma}[removal with cut-off coefficients]\label{lem:fc-homological}
Let the functions\/ $\mathsf h_0$, $\mathsf f$, $G$ and the set\/ $\mathsf S$ be as in
Lemma~\textup{\ref{lem:homological}}, except that the inequality for the divisors is
required only on the supports: for every $(k,j)\in\mathsf S$ there is a closed subset\/
$\mathcal D_{kj}$ of\/ $\mathcal D$ outside of which $G_{kj}$ vanishes and on which
$|j+k\cdot\partial_z\mathsf h_0|\ge c_1$. Define $S$ by \eqref{eq:homological}, with the
$(k,j)$-term put equal to zero outside\/ $\mathcal D_{kj}$. Then $S$ is of class $C^{r+2}$,
the homological equation in \eqref{eq:homological} holds on $\T^m\times\T\times\mathcal D$,
and all the conclusions of Lemma~\textup{\ref{lem:homological}} hold, with constants which
depend on the same quantities. If all the functions depend in addition on a parameter $E$,
the hypotheses hold for every $E$ and the norms of\/ $\mathsf h_0$ and $G$ include the
derivatives with respect to $E$, then the conclusions hold with norms which include these
derivatives.
\end{lemma}

\begin{proof}
Let\/ $\mathcal U_{kj}$ be the set of the points of\/ $\mathcal D$ at which
$|j+k\cdot\partial_z\mathsf h_0|>\frac12c_1$; it is open in\/ $\mathcal D$ and contains\/
$\mathcal D_{kj}$. On\/ $\mathcal U_{kj}$ the function
$G_{kj}/(2\pi i(j+k\cdot\partial_z\mathsf h_0))$ is of class $C^{r+2}$, with norms bounded in
terms of $c_1$ and of the norms of\/ $\mathsf h_0$ and $G_{kj}$, and it vanishes on\/
$\mathcal U_{kj}\setminus\mathcal D_{kj}$. The open sets\/ $\mathcal U_{kj}$ and\/
$\mathcal D\setminus\mathcal D_{kj}$ cover\/ $\mathcal D$, and the two definitions of the
$(k,j)$-term agree on their intersection; hence $S$ is of class $C^{r+2}$ with these bounds.
The homological equation holds term by term: on\/ $\mathcal U_{kj}$ by the definition, and
on\/ $\mathcal D\setminus\mathcal D_{kj}$ because both sides of the $(k,j)$-term vanish
there. The proof of Lemma~\ref{lem:homological} uses the divisors only through the
homological equation and the bounds for $S$; the extended phase space, the expansion of the
transformed Hamiltonian and the identity of the forms are unchanged. If a parameter $E$ is
present, the flow of $S(\cdot,t,\cdot\,;E)$ is taken at fixed $(t,E)$; it depends smoothly
on $E$, and the derivatives of all the formulas of the proof with respect to $E$ are
estimated in the same way, by the equations in variations with respect to the parameter.
If the set\/ $\mathcal D$ depends on $E$, the estimates are used on a set\/ $\mathcal D'$
which lies in\/ $\mathcal D$ at a distance from its complement which is bounded from below
uniformly in $E$, as in the application below.
\end{proof}

We now fix the widths of the domain of the chart in the eliminated variables. Let
$\rho_\psi,\rho_P\ge3$ be numbers, depending only on the design data, such that for
$E\in\cI_0'$ and\/ $|J-J_f(E)|\le6H_0$ the loops of the strong system
$(\mathsf K,V^{\mathrm d})$ used in Section~\ref{ss:edges-passage}, written in the lifted
variables $(\psi-\psi^{\mathrm d}_\circ,P)$, lie in the set\/ $|x|\le\rho_\psi-2$,
$|P|\le\rho_P-2$; here and below $|x|$ is the maximum of the absolute values of the
components. We put
\[
 \mathbb S_{\mathrm w}=\bigl\{(x,P)\in\R^l\times\R^l:\ |x|<\rho_\psi,\ |P|<\rho_P\bigr\},
 \qquad
 \mathbb V=\T\times\bigl(-\tfrac{5H}d,\tfrac{5H}d\bigr)\times\mathbb S_{\mathrm w},
\]
with the coordinates $(Y,j,x,P)$, $\zeta=(x,P)$, and the form
$\vartheta_{\mathrm w}=j\,dY+P\cdot dx$; the index distinguishes this form of the reduced
chart \textup{(}denoted by $\vartheta$ in Definition~\ref{def:ring-reduced}\textup{)} from
the relative strength $\vartheta$.

\begin{lemma}[two accuracies]\label{lem:fc-average}
There is a constant $C_{\mathrm w}$, depending only on the design data, not on $H$, and at
least the number $C_{\mathrm w}$ of Lemma~\textup{\ref{lem:fc-widths}}, and there are
$C_h$ and $\lambda_h>0$, depending in addition on the final representative and on $h$, with
the following properties. Assume $C_{\mathrm w}\xi_{\mathrm c}\le1$, $\lambda\le\lambda_h$
and $d\le h$, and let $E\in\cI^+$.
\begin{enumerate}[label=\textup{(\alph*)},leftmargin=*]
\item \emph{The saddle.} There is a function $\psi_\circ(J,E)$ of class $C^{r+7}$ such that
$\psi_\circ(J,E)$ is a saddle of the strong system $(\mathsf K(J,E),V(\cdot\,;J,E))$ and\/
$\|\psi_\circ-\psi^{\mathrm d}_\circ\|_{C^{r+7}}\le C_{\mathrm w}\xi_{\mathrm c}$. Let
\begin{gather*}
 m(J,E)=V\bigl(\psi_\circ(J,E);J,E\bigr),\\
 N(\zeta;J,E)=\tfrac12\,P\cdot\mathsf K(J,E)P+d\,T(J,P,E)
 +V\bigl(\psi_\circ(J,E)+x;J,E\bigr)-m(J,E) ,
\end{gather*}
where $T$ is the function of \eqref{eq:fc-kinetic}. Then $N(0;J,E)=0$,
$\partial_\zeta N(0;J,E)=0$,
\begin{equation}\label{eq:fc-P2}
 \bigl\|\mathbb J\,\partial^2_\zeta N(0;J,E)-L_0\bigr\|\le
 C_{\mathrm w}\bigl(|J-J_f(E)|+|E-E_*|+\xi_{\mathrm c}\bigr),
\end{equation}
the derivatives of $N$ of orders at most $r+6$ with respect to $(\zeta,J,E)$ on\/
$\mathbb S_{\mathrm w}$ are bounded by $C_{\mathrm w}$, and those of $m$ of orders at most
$r+7$ by $C_{\mathrm w}/\vartheta$.
\item \emph{The chart.} There is a local diffeomorphism\/ $\Xi=\Xi_E$ of class $C^{r+6}$
from $\widetilde{\mathcal V}=\mathbb V\times(\R/d\Z)$ into $\Reg$, injective on the part
where $|x|<\frac12$, such that $(\mathbb V,\vartheta_{\mathrm w},d,\Xi)$ is a reduced chart
of\/ $\Reg$ with $c_\Xi=d$ and the Hamiltonian
\begin{equation}\label{eq:fc-K}
 K=\mathsf h(j)+N(\zeta;J,E)+G(s,Y,j,\zeta),\qquad J=J_f(E)+dj,
\end{equation}
with $\mathsf h(j)=\mathsf h_0(j)+m(J_f+dj,E)-m(J_f,E)$,
where\/ $\mathsf h_0$ is the function of Lemma~\textup{\ref{lem:fc-wide}} for the energy $E$.
Here $\Xi=\Xi_0\circ\Phi\circ W^{-1}$, where $W$ is the change \eqref{eq:fc-wide} with this
$\psi_\circ$ and with $\psi_*=\psi^{\mathrm d}_\circ(J_f(E_*),E_*)$, applied at fixed $t=s/d$,
$\Phi$ is an exact symplectic change of the variables $(\psi,y,I,J)$ at fixed $(t,E)$ with
$\|\Phi-\id\|_{C^{r+1}}\le C_h\lambda$, and\/ $\Xi_0$ is the parametrization of the level by
the variables of the clock chart.
\item \emph{The wide error.} $G$ is slow, of order $r+6$ with the bound $C_h$, and, with
the norm with respect to $\xi$ taken over\/ $|\xi|\le3$,
\begin{equation}\label{eq:fc-xiw}
 \sup_s\bigl\|G(s,\cdot)\bigr\|_{C^{r+6}(Y,j,\zeta,\xi)}\le\xi_{\mathrm w},\qquad
 \xi_{\mathrm w}=C_{\mathrm w}(\xi_{\mathrm c}+\eta)+\bar C_h\,\bar d ,
\end{equation}
where $\bar C_h\ge C_h$ is the fixed constant defined after the lemma.
\item \emph{The inner accuracy.} On the part of the domain where\/ $|J-J_f(E)|\le4h$,
\begin{equation}\label{eq:fc-inner-G}
 \sup_s\bigl\|\tilde G(s,\cdot)\bigr\|_{C^{r+6}(Y,J,\zeta,E)}\le C_h\,(\eta+\bar d) .
\end{equation}
\end{enumerate}
\end{lemma}

The large constants which come from the small divisors of the remaining list and from the
derivatives of the cut-off enter only $C_h$, and in \eqref{eq:fc-xiw} they are multiplied
by $\bar d$.

\emph{Two fixed constants.} From now on $C_{\mathrm w}$ denotes the constant of
Lemma~\ref{lem:fc-average}. The statements of Lemma~\ref{lem:fc-widths} remain true for it,
because they remain true when $C_{\mathrm w}$ is increased, and it does not depend on $H$;
this is the constant of \eqref{eq:fc-H}. The constant $\bar C_h$ of \eqref{eq:fc-xiw} is
the largest of the constant $C_h$ of Lemma~\ref{lem:fc-average}\,(c) and of the constant
$C_h$ of Lemma~\ref{lem:fc-transition} below; both depend only on the design data, the
final representative and $h$, and neither depends on $\bar C_h$. It is fixed once for all,
so that $\xi_{\mathrm w}$ is a well-defined number, and it is the constant in the conditions
on $\bar C_h\,\bar d$ below.

The function $m$ collects all the terms which depend on $J$ only: the zero
harmonic of $B_*/\vartheta$, which for $n\ge4$ contains the term $\widehat V_0(0)/\vartheta$
of size $1/\vartheta$, and the value of the strong potential at its saddle. It is kept in
the integrable part: it is not small on the strip, but its derivatives with respect to $j$
carry the factor $d$.

\begin{proof}
\emph{The level function.} By Lemma~\ref{lem:level-F} with the order $r+7$ and by
\eqref{eq:fc-r}, the reduced Hamiltonian of $H+F$ on the level $E$ is
$\mathfrak h_F=\mathfrak h+\lambda\,\mathsf r_EB+\varrho_2$ with
$\|\varrho_2\|_{C^{r+7}}\le C\lambda^2$, the norms including the derivatives in $E$.

\emph{The removal.} Let $C_I$ be a bound for $|\partial_I\mathfrak h_I|$ and
$|\partial_I\mathfrak h_J|$ near the strip, let $\kappa_{\max}$ be the largest of the numbers
$|\kappa_\psi|+|\kappa_y|$ for $k\in\mathsf S_*$, and
$\rho_I=\min(c_{\mathrm w},c_h,C_{\mathrm w}^{-1})/(2C_I\kappa_{\max}+1)$. We apply
Lemma~\ref{lem:fc-homological}, with the angles $(\psi,y)$, the actions $z=(I,J)$, the
parameter $E$, the function\/ $\mathsf h_0=\mathfrak h(\cdot\,,E)$ on the set\/
$\mathcal D=\{|J-J_f(E)|\le6H,\ |I-I_*(J,E)|\le\rho_I\}$, the small parameter $\lambda$ and
\[
 G=\sum_{k\in\mathsf S_{\mathrm w}}b_k\,e_k+\sum_{k\in\mathsf S_{\mathrm f}}
 \chi\Bigl(\frac{J-J_f(E)}h\Bigr)\,b_k\,e_k,\qquad
 \mathsf f=\lambda\,(\mathsf r_EB-G)+\varrho_2 .
\]
The divisor of $e_k$ at $z$ is $\kappa_t+\kappa_\psi\cdot\mathfrak h_I(z)+\kappa_y\mathfrak
h_J(z)$,
which differs from $\delta_k(J,E)$ by at most $C_I\kappa_{\max}|I-I_*(J,E)|$. By
Lemma~\ref{lem:fc-widths} and the choice of $\rho_I$ it is at least $c_{\mathrm w}$ in
absolute value on\/ $\mathcal D$ for $k\in\mathsf S_{\mathrm w}$, and at least $c_h$ on the
support of the cut-off for $k\in\mathsf S_{\mathrm f}$. The norms of $G$ in $C^{r+9}$ and of\/
$\mathsf f$ in $C^{r+7}$ are bounded by $C_h$ and by $C_h\lambda$. We take for\/
$\mathcal D'$ the set where $|J-J_f(E)|\le\frac{11}2H$ and $|I-I_*(J,E)|\le\frac12\rho_I$.
The lemma gives, for $\lambda\le\lambda_h$, an exact symplectic change $\Phi$ at fixed
$(t,E)$, $\|\Phi-\id\|_{C^{r+1}}\le C_h\lambda$, which transforms the reduced system into
the system of the Hamiltonian
\begin{equation}\label{eq:fc-avH}
 \mathcal H=\mathfrak h+\lambda\Bigl[\mathsf r_E(B-B_*)
 +\sum_{k\in\mathsf S_*\cap\Gamma_\Pi}b_k\,e_k
 +\sum_{k\in\mathsf S_{\mathrm f}}\Bigl(1-\chi\Bigl(\frac{J-J_f(E)}h\Bigr)\Bigr)b_k\,e_k\Bigr]
 +\varrho_2+\varrho,
\end{equation}
with $\|\varrho\|_{C^{r+6}}\le C_h\lambda^2$, and the forms are related by
\eqref{eq:homological-form}. Here we used\/
$\mathsf r_EB=\mathsf r_E(B-B_*)+\sum_{k\in\mathsf S_*}b_ke_k$ and the partition of\/
$\mathsf S_*$ into $\mathsf S_*\cap\Gamma_\Pi$, $\mathsf S_{\mathrm w}$ and\/
$\mathsf S_{\mathrm f}$.

\emph{The saddle.} Write $V=V^{\mathrm d}+V^{\mathrm c}$. A harmonic belongs to\/
$\Gamma_\Pi$ if and only if it does not depend on $(y,t)$; so the sum of the harmonics of\/
$\Gamma_\Pi$ of a function is its average over $(y,t)$, an operation which does not
increase the norms $C^k$. Let
$\mathsf f_{\mathrm c}=\vartheta^{-1}\mathsf r_E(B_*-B_{\mathrm d})$, a function of
$(\psi,y,t,z,E)$ whose norm in $C^{r+8}$ is at most $C_{\mathrm w}\xi_{\mathrm c}$ by
\eqref{eq:fc-sizes}. The function $V^{\mathrm c}$ is the average of\/ $\mathsf f_{\mathrm c}$
over $(y,t)$ at the points $z=(I_*(J,E),J)$; hence
$\|V^{\mathrm c}\|_{C^{r+8}(\psi,J,E)}\le C_{\mathrm w}\xi_{\mathrm c}$, with a constant which
does not depend on the spectrum of the corrections. The matrix
$\partial^2_\psi V^{\mathrm d}(\psi^{\mathrm d}_\circ;J,E)$ is invertible with a uniformly
bounded inverse, because the saddle operator has no eigenvalue $0$. By the implicit function
theorem, applied to $\partial_\psi V(\psi;J,E)=0$ on the compact family of
Lemma~\ref{lem:fc-widths}(a), for $C_{\mathrm w}\xi_{\mathrm c}\le1$ (after an increase of
$C_{\mathrm w}$) there is a unique critical point $\psi_\circ(J,E)$ near
$\psi^{\mathrm d}_\circ(J,E)$, with the stated bound; the saddle operator changes by at most
$C_{\mathrm w}\xi_{\mathrm c}$, so $\psi_\circ$ is a saddle. The properties of $N$ follow
from \eqref{eq:fc-kinetic}, because $T$ is of the third order in $P$, and
\eqref{eq:fc-P2} follows from Lemma~\ref{lem:fc-widths}(a)(v) and
$|J-J_f(E_*)|\le|J-J_f(E)|+C|E-E_*|$. The bound for $m$ holds because the only term of $V$
of size larger than a constant is the zero harmonic $\vartheta^{-1}b_0$.

\emph{The chart.} We pass to the variables of Lemma~\ref{lem:fc-wide} in the variables
$(\psi,y,I,J)$ produced by $\Phi$, and to the time $s=d\,t$. By
\eqref{eq:homological-form}, \eqref{eq:fc-wide-form} and Lemma~\ref{lem:reduction}, on the
level
\[
 p\cdot d\theta=d\cdot\bigl(j\,dY+P\cdot dx-K\,ds\bigr)
 +J_f\,dy+I_f\cdot d\psi-\frac{c_0}d\,ds+d\bigl(R_{\mathrm w}+\sigma_\lambda\bigr),
 \qquad K=\frac{\mathcal H-c_0}{d^2},
\]
with the constant $c_0=\mathfrak h(I_f,J_f,E)+d^2m(J_f,E)$, where $\mathcal H$ is expressed in
the new variables. The form $J_f\,dy+I_f\cdot d\psi-(c_0/d)\,ds$ is closed. The time $s$
increases along the flow by Lemma~\ref{lem:reduction}, since $\Phi$ preserves $t$. Hence
$(\mathbb V,\vartheta_{\mathrm w},d,\Xi)$ is a reduced chart with $c_\Xi=d$, provided that its image lies
in the domain of\/ $\Phi$ and in $\Reg$: on\/ $\mathbb V$ we have $|J-J_f(E)|<5H$ and
$|I-I_*(J,E)|<d\rho_P$, and this lies in\/ $\mathcal D'$ and, by
Lemma~\ref{lem:fc-widths}(a)(i), in $\Reg$ after the change $\Phi$, if $\lambda_h$ is so
small that $d\rho_P+C_h\lambda\le\frac12\min(\rho_I,C_{\mathrm w}^{-1})$ for
$\lambda\le\lambda_h$;
here we use that the actions of the point of the level of $H+F$ with the coordinates $z$
differ from $p(z,E)$ by at most $C\lambda$, by Lemma~\ref{lem:level-F}.
The map $W^{-1}$ is injective where $|x|<\frac12$: two points with the same $(\psi,y,I,J,t)$
modulo the periods have the same $j$ and $P$, their components $x$ differ by an integer
vector of norm less than one, hence coincide, and then their angles $Y$ and times $s$ agree
modulo $1$ and $d$. Since $\Phi$ and $\Xi_0$ are injective, so is $\Xi$ on this part.

\emph{The Hamiltonian.} By \eqref{eq:fc-kinetic} the term $(\mathfrak h-c_0)/d^2$ of $K$ is
$\mathsf h_0(j)+\frac12P\cdot\mathsf KP+d\,T-m(J_f,E)$. Since $\lambda/d^2=1/\vartheta$, the
resonant term of \eqref{eq:fc-avH} gives
\[
 \frac1\vartheta\sum_{k\in\mathsf S_*\cap\Gamma_\Pi}b_k\bigl(I_*(J)+dP,J,E\bigr)
 e^{2\pi i\kappa_\psi\cdot\psi}=m(J,E)+\bigl(V(\psi_\circ+x;J,E)-m(J,E)\bigr)+G_P,
\]
with $G_P=\vartheta^{-1}\sum\bigl(b_k(I_*(J)+dP,J,E)-b_k(I_*(J),J,E)\bigr)
e^{2\pi i\kappa_\psi\cdot\psi}$. This gives \eqref{eq:fc-K} with
\[
 G=G_P+\frac{\mathsf r_E(B-B_*)}\vartheta+\frac1\vartheta\sum_{k\in\mathsf S_{\mathrm f}}
 \Bigl(1-\chi\Bigl(\frac{J-J_f(E)}h\Bigr)\Bigr)b_k\,e_k
 +\frac{\varrho_2+\varrho}{\lambda\vartheta},
\]
all the functions being evaluated at the point $(\psi,y,t,I,J)$ which corresponds to
$(s,Y,j,x,P)$.

\emph{The estimates.} If $u(\psi,y,t,I,J,E)$ satisfies $\|u\|_{C^k}\le A$ with the
derivatives taken in $(\psi,y,I,J,E)$, then the function
$\tilde u(s,Y,J,x,P,E)=u(\psi,y,s/d,I,J,E)$, where $(\psi,y,I,J)$ is given by the inverse of
\eqref{eq:fc-wide} at the energy $E$, has the norm at most $C_{\mathrm w}A$ in
$C^k(Y,J,x,P,E)$: the inverse change has bounded derivatives with respect to $(Y,J,x,P,E)$
on\/ $\mathbb V$, because $\psi_\circ$, $I_*$ and $\psi_*-\psi_\circ$ are bounded with their
derivatives. Thus all the terms of $G$ are slow. We estimate them in the original
variables. The term $G_P$ is the difference of the values at $I=I_*(J)+dP$ and at
$I=I_*(J)$ of the average over $(y,t)$ of the function $\vartheta^{-1}\mathsf r_EB_*$,
whose norm in $C^{r+7}$ is at most $C_{\mathrm w}/\vartheta$; so it is $d\,\vartheta^{-1}$
times a function bounded in $C^{r+6}$ by $C_{\mathrm w}\rho_P$, which is at most
$C_{\mathrm w}\bar d$.
By \eqref{eq:fc-sizes} the second term is at most $C_{\mathrm w}\eta$. In the third term,
since $b^{\mathrm d}_k=0$ for $k\notin\mathsf S_{\mathrm d}$, the sum
$\vartheta^{-1}\sum_{k\in\mathsf S_{\mathrm f}}b_ke_k$ is the function\/
$\mathsf f_{\mathrm c}$ of the step ``The saddle'' of the proof minus its average over
$(y,t)$ and minus its harmonics with $k\in\mathsf S_{\mathrm w}$; the set\/ $\mathsf S_{\mathrm w}$ is finite and is determined
by the design data, and a single harmonic of a function is bounded in $C^k$ by its norm in
$C^k$ times a constant depending on the wave vector. Hence this sum is at most
$C_{\mathrm w}\xi_{\mathrm c}$ in $C^{r+7}$, with a constant which does not depend on the
spectrum of the final representative. The cut-off factor is a function of $J-J_f(E)=dj$; in the variables
$(Y,j,\zeta,\xi)$ its derivatives of positive order with respect to $j$ are bounded by
$C_h\,d$, and its derivatives with respect to $\xi$ at fixed $j$ vanish. Hence the third
term is at most $C_{\mathrm w}\xi_{\mathrm c}+C_h\,d$ in $C^{r+6}(Y,j,\zeta,\xi)$, and at
most $C_h$ as a slow function. The last term is at most
$C_h\lambda^2/(\lambda\vartheta)\le C_h\,\bar d$. This proves (c). On the set
$|J-J_f(E)|\le4h$ the cut-off factor $1-\chi$ vanishes together with all its derivatives, and
the remaining terms give (d).
\end{proof}

\subsection{The fold chart}\label{ss:fc-chart}

\begin{definition}\label{def:fc-chart}
Let $k\ge3$. A \emph{fold chart} of class $C^k$ in $\Reg$ consists of the same data as a
twist chart \textup{(}Definition~\ref{def:ring-twist}\textup{)}: a reduced chart
$(\mathbb V,\vartheta,d,\Xi)$ of\/ $\Reg$ with the Hamiltonian $\mathcal K$, an open
interval\/ $\mathsf P$, a map\/ $\imath$, a tube\/ $\mathcal N$, a sign $\sigma$, functions\/
$\mathsf h$, $g$, $\mathfrak G$, maps\/ $\mathsf W^s$, $\mathsf W^u$, and numbers\/
$\mathsf t_+$, $\mu_f$, $C_f$, $r_f$, which satisfy \ref{T1r}--\ref{T4r} with the inequality
$\mathsf t_-\le\mathsf h''\le\mathsf t_+$ of \ref{T1r} replaced by\/
$|\mathsf h''|\le\mathsf t_+$. The restricted system, its step $f$ and the lift of $f$ close
to $(a,p)\mapsto(a+d\,\mathsf h'(p),p)$, the strong fibres and the labels are defined as for
a twist chart.
\end{definition}

The following lemma is Proposition~\ref{prop:ring-normal} without the lower bound for the
twist, with a parameter, and with constants which do not depend on the length of the
interval.

\begin{lemma}[the elimination on a long strip]\label{lem:fc-normal}
Let $r\ge2$, $C_0\ge1$, $\mathsf t_+>0$, $\rho_1>0$, and let $L_0$ be a hyperbolic
Hamiltonian operator on $\R^{2(m-1)}$. There are positive numbers $\xi_0$, $\rho$, $C$,
$\mu_f$, $C_f$, $r_f$, depending only on these data, with the following property. Let\/
$\mathsf P_1\subset\mathsf P_0$ be open intervals such that the distance from\/ $\mathsf P_1$
to $\R\setminus\mathsf P_0$ is at least $1$, let\/ $\cI$ be an interval, $d\in(0,1]$, let\/
$\cI_{kd}$ denote the closed $kd$-neighbourhood of\/ $\cI$, and for every $E\in\cI_{3d}$ let
$(\mathbb V,\vartheta,d,\Xi_E)$ be a reduced chart of\/
$\Reg_{F,E}$ as in Proposition~\textup{\ref{prop:ring-normal}}, with the Hamiltonian
$\mathcal K_E=\mathsf h_0(J;E)+N(\zeta;J,E)+G(s,Y,J,\zeta;E)$ for $J\in\mathsf P_0$. For
$E_0\in\cI$ let $\xi=(E-E_0)/d$, and assume, for all $E_0\in\cI$ and all $E$ with
$|\xi|\le3$, with the derivatives taken with respect to $(Y,J,\zeta,\xi)$:
\begin{enumerate}[label=\textup{(\roman*)},leftmargin=*]
\item $|\mathsf h_0''|\le\mathsf t_+$, and the derivatives
$\partial_J\partial^\beta_{(J,\xi)}\mathsf h_0$ with
$1\le|\beta|\le r+5$ are bounded by $C_0$;
\item $N$ is of class $C^{r+6}$ in $(\zeta,J,\xi)$, with derivatives of orders at most $r+6$
bounded by $C_0$ for $|\zeta|<3\rho_1$, $N(0;J,E)=0$, $\partial_\zeta N(0;J,E)=0$ and\/
$\|\mathbb J\partial^2_\zeta N(0;J,E)-L_0\|\le\epsilon^0_1$, where $\epsilon^0_1$ is the
number of Theorem~\textup{\ref{thm:hyp}};
\item $\sup_s\|G(s,\cdot)\|_{C^{r+6}}\le\epsilon_2\le\xi_0$, the norm including the
derivatives with respect to $\xi$.
\end{enumerate}
Then for every $E\in\cI_{2d}$ there are objects which satisfy all the requirements of a fold
chart of class $C^{r+1}$ in $\Reg_{F,E}$ with this reduced chart, the sign $\sigma=1$, the
interval\/ $\mathsf P=\mathsf P_1$, the function\/ $\mathsf h=\mathsf h_0(\cdot\,;E)$ and the
numbers $\mathsf t_+$, $\mu_f$, $C_f$, $r_f$, except possibly the injectivity of\/
$\Xi\circ\imath$, which holds if\/ $\Xi$ is injective on the set where $|\zeta|<\rho$. All the
conclusions of Theorem~\textup{\ref{thm:hyp}}, Remark~\textup{\ref{rem:hyp}(1)} and
Proposition~\textup{\ref{prop:ring-normal}} hold, with the graph\/ $\mathsf Z$, the
canonization $\Psi_s$, the function $g$ and the tube
$\mathcal N=\{(Y,J,\zeta,s):|\zeta|<\rho,\ (\Psi_s^{-1}(Y,J))_2\in\mathsf P_1\}$, and all
the bounds of these statements hold with the norms which include the derivatives with
respect to $\xi$, for $E_0\in\cI$ and\/ $|\xi|\le2$. The objects at the energy $E$ are those
obtained by
Theorem~\textup{\ref{thm:hyp}} for the system at this energy, without the parameter.
\end{lemma}

\begin{proof}
We go through the proofs of Theorem~\ref{thm:hyp} and Proposition~\ref{prop:ring-normal}.

\emph{The extension.} In the proof of Proposition~\ref{prop:ring-normal} we take for\/
$\mathsf P_1'$ the $\frac14$-neighbourhood of\/ $\mathsf P_1$, and the cut-off functions of
$J$ with transition intervals of length $\frac14$ inside the $\frac34$-neighbourhood
of\/ $\mathsf P_1$. The function\/ $\mathsf h_0$ is extended as follows: let $\hat\chi(J)$ be
such a cut-off function equal to one on\/ $\mathsf P_1'$; we replace\/ $\mathsf h_0''$ by\/
$\hat\chi\,\mathsf h_0''$ and keep the values of\/ $\mathsf h_0$ and\/ $\mathsf h_0'$ at a
point
of\/ $\mathsf P_1'$. The extended function coincides with\/ $\mathsf h_0$ on\/
$\mathsf P_1'$, and its derivatives $\partial_J\partial^\beta_{(J,\xi)}$, $1\le|\beta|\le r+5$,
are bounded by $3C_0$: outside\/ $\mathsf P_1'$ the derivative\/ $\mathsf h_0'$ is changed
by the integral of\/ $\hat\chi\mathsf h_0''$ over an interval of length at most $1$. All the
other modifications of that proof involve only these cut-off functions. Hence the
constants do not depend on the lengths of the intervals.

\emph{The parameter.} We replace $E$ by $E_0+d\,\varkappa(\xi)$, where $\varkappa$ is a fixed
smooth function with $\varkappa(\xi)=\xi$ for $|\xi|\le2$, $|\varkappa|\le3$ and bounded
derivatives; then $E_0+d\varkappa(\xi)\in\cI_{3d}$ for all $\xi\in\R$. In Step~2 of the proof
of Theorem~\ref{thm:hyp} the variable
$\xi$ is added to the central variables, with the velocity zero and with the weight $M_1$ in
the norm of\/ $\mathsf E_c$, as the parameter $e$. The new contributions to $D_uR$ are the
derivatives with respect to $\xi$ of the velocity\/ $\mathsf h_0'$ of $Y$, bounded by $C_0$
by (i), of the terms with $N$ and of the cut-off terms; the latter vanish at $\zeta=0$ to
the same orders as the corresponding derivatives with respect to $J$. In the norm of\/
$\mathsf E_c$ the contributions to the velocities of $Y$ and of $\zeta$ are divided by
$M_1$. The contribution to the velocity of $J$, the derivative of $-\varphi\,\partial_YG$
with respect to $\xi$, is not, because this velocity carries the weight $M_1$ as well; it is
bounded by $C\epsilon^0_2$, which is at most the term $CM_1\epsilon^0_2/\rho$ of Step~2,
since we may take $\rho\le1$. Hence the estimate of $\|D_uR\|$ in Step~2
holds with other constants, the order of the choices of $M_1$, $\epsilon^0_1$, $\rho$ and
$\epsilon^0_2$ is unchanged, and $\epsilon^0_1$ still depends only on $q'$, $r$ and $L_0$,
because the term with $\epsilon_1$ is unchanged. By Theorem~\ref{thm:graph} and
Remark~\ref{rem:graph-parameters}(2) the graph is of class $C^{r+3}$ in $(Y,J,e,\xi)$, and
the estimate $\|Z(s,\cdot,e)\|_{C^{r+2}}\le C|e|$ of Step~2 holds with the derivatives in
$\xi$ included. Since $\xi$ has the velocity zero, the uniqueness in
Theorem~\ref{thm:graph}(a) shows that for fixed $\xi$, $|\xi|\le2$, the graph is that of the
system at the energy $E_0+d\xi$; in particular it does not depend on $E_0$. Steps~3--5 are
carried out at fixed $(s,\xi)$; the forms, the fields $\mathsf X_\tau$, their flows and the
functions $b_\tau$, $\mathfrak G$ and $G_2$ are obtained from\/ $\mathsf Z$ by operations at
fixed $\xi$, so they depend smoothly on $\xi$ and satisfy the estimates of these steps with
the derivatives in $\xi$ included. Theorem~\ref{thm:fibres} applies to the system with the
parameter, which gives the fibres.

\emph{The twist.} In the proof of Proposition~\ref{prop:ring-normal} the lower bound for
$\sigma\mathsf h_0''$ is used only in the statement of \ref{T1r}; the function\/
$\mathsf h_0$ enters the proof only through \ref{P1}. With $\sigma=1$ the proof gives
\ref{T1r} with $|\mathsf h''|\le\mathsf t_+$, and \ref{T2r}--\ref{T4r}.
\end{proof}

\begin{proposition}[the fold chart]\label{prop:fc-chart}
There are positive numbers $\xi_{\mathrm f}$, $\rho$, $C$, $\mu_f$, $C_f$, $r_f$, depending
only on the design data, with the following property. Let $H$ satisfy \eqref{eq:fc-H}, let
the final representative, $h$ and\/ $\cI$ be chosen as in Section~\textup{\ref{ss:fc-setting}},
and assume
\begin{equation}\label{eq:fc-chart-cond}
 7\,C_{\mathrm w}\bigl(\xi_{\mathrm c}+|\cI|+3d\bigr)\le\epsilon^0_1,\qquad
 \xi_{\mathrm w}\le\xi_{\mathrm f},\qquad\lambda\le\lambda_h,\qquad d\le h,\qquad
 \cI_{3d}\subset\cI^+ .
\end{equation}
Then for every $E\in\cI_{2d}$ there is a fold chart\/ $\mathfrak F(E)$ of class $C^{r+1}$ in
$\Reg$ with the following properties.
\begin{enumerate}[label=\textup{(\alph*)},leftmargin=*]
\item Its reduced chart is that of Lemma~\textup{\ref{lem:fc-average}(b)}, with $c_\Xi=d$
and the Hamiltonian \eqref{eq:fc-K}; its sign is $\sigma=1$, its interval is\/
$\mathsf P_f=(-4H/d,4H/d)$, its function\/ $\mathsf h$ is that of \eqref{eq:fc-K}, and
\begin{equation}\label{eq:fc-h}
 d\,\mathsf h'(p)=\Omega(J_f+dp,E)+d^2\,\partial_Jm(J_f+dp,E),\qquad
 \mathsf h''(p)=\partial_J\Omega(J_f+dp,E)+d^2\,\partial^2_Jm(J_f+dp,E),
\end{equation}
with\/ $|\mathsf h''|\le\mathsf t_+$ and\/ $|d^2\partial^i_Jm|\le C_{\mathrm w}\,d\,\bar d$
for $i\le r+7$.
\item $\imath(s,a,p)=\bigl(\Psi_s(a,p),\mathsf Z(s,\Psi_s(a,p)),s\bigr)$, where the graph
function $\zeta=\mathsf Z(s,Y,j)$ and the canonization $\Psi_s$ satisfy\/
$|\mathsf Z|\le\frac12\rho$,
\begin{gather*}
 \sup_s\|\mathsf Z(s,\cdot)\|_{C^{r+2}}\le C\xi_{\mathrm w},\qquad
 \sup_s\|(\partial_s+\mathsf h'(j)\partial_Y)\mathsf Z(s,\cdot)\|_{C^{r+1}}\le C\xi_{\mathrm
 w},\\
 \sup_s\|\Psi_s-\id\|_{C^{r+1}}\le C\xi_{\mathrm w}^2 ,
\end{gather*}
$\sup_s\|g(s,\cdot)\|_{C^{r+1}}\le C\xi_{\mathrm w}$, and these functions are periodic in $s$
with the period $d$ and in $Y$, $a$ with the period $1$. The norms are taken in the
variables $(Y,j,\xi)$, respectively $(a,p,\xi)$, $\xi=(E-E_0)/d$, $|\xi|\le2$, for every
$E_0\in\cI$.
\item The tube is $\mathcal N=\{|\zeta|<\rho,\ (\Psi_s^{-1}(Y,j))_2\in\mathsf P_f\}$; it
contains the set where $|j|<4H/d-1$, $|\zeta|<\rho$, and is contained in the set where
$|j|<4H/d+1$. The numbers of the fibres are $\mu_f$, $C_f$, $r_f$.
\item The frame of the chart is the pair of the vectors $w_a,w_s\in\Z^n$ dual to the rows
$k_m$, $k_n$ of the weak angle and of the clock, as in
Proposition~\textup{\ref{prop:edges-chart}(b)}.
\end{enumerate}
Moreover $C\ge1$, and $\xi_{\mathrm f}\le1/(10C)$ and\/ $2l\,C^2\xi_{\mathrm f}^2\le\frac12$,
where $l=n-2$ is the number of the strong angles; thus, by \textup{(b)},
$C\xi_{\mathrm w}\le\frac1{10}$, $\sup_s\|g(s,\cdot)\|_{C^2}\le\frac1{10}$ and
$\sup_s\|\Psi_s-\id\|_{C^1}\le C\xi_{\mathrm w}^2\le\frac1{100}$.
\end{proposition}

\begin{proof}
We apply Lemma~\ref{lem:fc-normal} to the reduced charts of Lemma~\ref{lem:fc-average}, with
the kept pair $(Y,j)$ in the role of $(Y,J)$, with\/ $\mathsf P_0=(-5H/d,5H/d)$,
$\mathsf P_1=\mathsf P_f$ \textup{(}the distance is $H/d\ge1$\textup{)}, a number
$\rho_1\le\frac13$ which depends only on the design data \textup{(}it is fixed in
\ref{O12}\textup{)},
the function\/ $\mathsf h$ of \eqref{eq:fc-K} in the role of\/ $\mathsf h_0$, the function $N$
and the error $G$. By Lemma~\ref{lem:fc-wide}(b) and Lemma~\ref{lem:fc-average}(a),
$\mathsf h'(j)=\Omega(J)/d+d\,\partial_Jm(J,E)$, which is \eqref{eq:fc-h}. At fixed $j$ we have
$\partial_\xi(\Omega(J,E)/d)=\partial_E\Omega+J_f'\partial_J\Omega$, and
$\partial_j=d\,\partial_J$; since $d^2/\vartheta=d\bar d\le1$, the hypothesis (i) holds with
$C_0=C_{\mathrm w}$ and with the number\/ $\mathsf t_+$ of Lemma~\ref{lem:fc-widths}, because
$C_{\mathrm w}d\bar d\le\bar C_h\bar d\le\xi_{\mathrm w}\le\xi_{\mathrm f}\le1$. The function $N$ satisfies (ii) by
Lemma~\ref{lem:fc-average}(a): $N$ is slow, so its derivatives in $(j,\xi)$ are bounded, and
by \eqref{eq:fc-P2}, $|J-J_f(E)|\le5H$, $|E-E_*|\le|\cI|+3d$ for $E\in\cI_{3d}$,
\eqref{eq:fc-H} and \eqref{eq:fc-chart-cond}, the deviation from $L_0$ is at most
$\epsilon^0_1$. The hypothesis (iii) holds with
$\epsilon_2=\xi_{\mathrm w}$ by \eqref{eq:fc-xiw}. The constants $\xi_0$, $\rho$, $C$,
$\mu_f$, $C_f$, $r_f$ of Lemma~\ref{lem:fc-normal} depend on $C_{\mathrm w}$, $\mathsf t_+$,
$\rho_1$ and $L_0$ only; we may take $C\ge1$, and we put
$\xi_{\mathrm f}=\min\{\xi_0,\,1/(10C),\,1/(2C\sqrt l)\}$, which gives the last assertion,
since $C\xi_{\mathrm w}^2\le\frac1{10}\xi_{\mathrm w}\le\frac1{100}$. The map\/ $\Xi$ is
injective where $|x|<\frac12$, and $\rho\le\rho_1\le\frac13$, so\/ $\Xi\circ\imath$ is
injective. This gives (a)--(c). For (d), the time $s$ is proportional to the clock, the change $\Phi$ is isotopic
to the identity, and $Y-y$ is a function which is single-valued on the graph, since the
strong angles stay in a bounded set of the lift; as in
Proposition~\ref{prop:edges-chart}(b) the circle of $a$ has the winding of the circle of
$y$, and the circle of $s$ that of the clock.
\end{proof}

The graph has a second system of coordinates, the restriction of $(Y,j)$: a point of the
section $s=0$ of the graph with the coordinates $(a,p)$ is the point $(Y,j,\mathsf Z(0,Y,j))$
with $(Y,j)=\Psi_0(a,p)$. We call $(Y,j)$ the \emph{graph coordinates}. In them the
motion on the graph is that of the system of the chart, without a change of the angle; this
is used in Section~\ref{ss:fc-centre}.

\begin{lemma}[the step]\label{lem:fc-step}
Let a fold chart be given, with $\epsilon_g=\sup_s\|g(s,\cdot)\|_{C^2}\le\frac12$, and
let\/ $\mathsf P'\subset\mathsf P$ be the interval whose ends are at the distance $1$ from
those of\/ $\mathsf P$. Then:
\begin{enumerate}[label=\textup{(\alph*)},leftmargin=*]
\item the step $f$ is defined on $\R\times\mathsf P'$, and for $(a',p')=f(a,p)$
\[
 \bigl|a'-a-d\,\mathsf h'(p)\bigr|\le(1+\mathsf t_+)\,d\,\epsilon_g,\qquad
 |p'-p|\le d\,\epsilon_g ;
\]
\item $f$ preserves the form $dp\wedge da$ and is exact: $f^*(p\,da)-p\,da=d\mathsf L_0$,
where\/ $\mathsf L_0(a,p)$ is the integral of the form $p\,da-\widehat{\mathcal H}\,ds$ along
the solution of the restricted system from $(0,a,p)$ to $(d,a',p')$;
\item with the multiplier $\mu=1/(c_\Xi\sigma)$ and the constants $\beta_s,\beta_a$ and the
function $V$ of \eqref{eq:ring-forms}, which are defined for a fold chart in the same way,
$\mathsf L_0(a,p)=\mu\,\mathcal I(a,p)+V(d,a',p')-V(0,a,p)+\beta_a(a'-a)+\beta_sd$, where
$\mathcal I(a,p)$ is the integral of the action form $p\cdot d\theta$ along the
corresponding arc of an orbit of $\phi^t$ \textup{(}this form is denoted by $\lambda$ in
Section~\ref{ss:dyn-level}; in the present section $\lambda$ is the amplitude\textup{)}.
\end{enumerate}
\end{lemma}

\begin{proof}
(a) Along a solution $\dot a=\mathsf h'(p)+\partial_pg$ and $\dot p=-\partial_ag$, so
$|p(s)-p|\le d\epsilon_g<1$ for $0\le s\le d$ as long as the solution exists, and it stays
in\/ $\mathsf P$. Then $|\mathsf h'(p(s))-\mathsf h'(p)|\le\mathsf t_+d\epsilon_g$, which gives
the first inequality. (b) is the formula for the first variation of the action, as in the
proof of Lemma~\ref{lem:ring-gf}; the form $dp\wedge da$ is the differential of $p\,da$.
(c) The derivation of \eqref{eq:ring-forms} and the proof of Lemma~\ref{lem:ring-action} use
only \ref{T1r} and \eqref{eq:ring-reduced}.
\end{proof}

\begin{lemma}[windows]\label{lem:fc-window}
Let\/ $\mathfrak F(E)$ be a fold chart of Proposition~\textup{\ref{prop:fc-chart}}, let\/
$\mathsf P_\flat\subset\mathsf P_f$ be an open interval, let $\sigma_\flat=\pm1$ and
$0<\mathsf t_-\le\mathsf t_+$, and assume
$\mathsf t_-\le\sigma_\flat\mathsf h''\le\mathsf t_+$ on\/ $\mathsf P_\flat$. Put
$\tilde p=\sigma_\flat p$, $\widetilde{\mathsf P}=\sigma_\flat\mathsf P_\flat$, and
\[
 \tilde\imath(s,a,\tilde p)=\imath(s,a,\sigma_\flat\tilde p),\quad
 \tilde{\mathsf h}(\tilde p)=\sigma_\flat\mathsf h(\sigma_\flat\tilde p),\quad
 \tilde g=\sigma_\flat\,g(s,a,\sigma_\flat\tilde p),\quad
 \tilde{\mathfrak G}=\mathfrak G(s,a,\sigma_\flat\tilde p),
\]
$\widetilde{\mathcal N}=\{|\zeta|<\rho,\ (\Psi^{-1}_s(Y,j))_2\in\mathsf P_\flat\}$, and let\/
$\widetilde{\mathsf W}^{s,u}$ be the restrictions of\/ $\mathsf W^{s,u}$ to the bases with
$p\in\mathsf P_\flat$, written in $\tilde p$. With the reduced chart of\/ $\mathfrak F(E)$ and
the numbers $\mu_f$, $C_f$, $r_f$ these objects form a twist chart of class $C^{r+1}$ in
$\Reg$, with the sign $\sigma_\flat$ and the twist bounds $\mathsf t_\pm$. Its restricted
system is that of the fold chart, written in $(a,\tilde p)$; in particular the two steps
coincide.
\end{lemma}

\begin{proof}
Since $p\,da-\widehat{\mathcal H}\,ds=\sigma_\flat\bigl(\tilde p\,da-(\tilde{\mathsf h}
+\tilde g)\,ds\bigr)$, \ref{T1r} for the fold chart gives \ref{T1r} with the sign
$\sigma_\flat$, and $\tilde{\mathsf h}''(\tilde p)=\sigma_\flat\mathsf h''(p)$. The
Hamiltonian system of $\tilde{\mathsf h}+\tilde g$ with respect to $d\tilde p\wedge da$ is
the restricted system written in $(a,\tilde p)$, because both the Hamiltonian and the
momentum are multiplied by $\sigma_\flat$. This gives \ref{T2r}. The set\/
$\widetilde{\mathcal N}$ is open and contains the image of\/ $\tilde\imath$. A solution which
stays in\/ $\widetilde{\mathcal N}\subset\mathcal N$ for all times lies on the graph by
\ref{T3r}, and its points $\Psi_s(a,p)$ satisfy $p\in\mathsf P_\flat$ by the definition of\/
$\widetilde{\mathcal N}$; this is \ref{T3r}. The properties \ref{T4r} are inherited, the
converse part because $\widetilde{\mathcal N}\subset\mathcal N$.
\end{proof}

The space\/ $\mathbb V$ of the reduced chart is a set of lifted strong angles, and\/ $\Xi$
identifies its points which correspond to the same angles. For the passage of the fold
the loops of the strong systems must return to the graph; for this the chart is considered
on the torus of the angles, as in Section~\ref{ss:edges-chart}.

\begin{lemma}[the chart on the torus of the angles]\label{lem:fc-torus}
Let\/ $\mathfrak F(E)$ be a fold chart of Proposition~\textup{\ref{prop:fc-chart}}. Let\/
$\mathbb V^\circ$ be the set of the points $(\psi,y,I,J)$, with the angles
$(\psi,y)\in\T^l\times\T$, such that\/ $|J-J_f(E)|<5H$ and\/ $|I-I_*(J,E)|<d\rho_P$, with
the form
\[
 \vartheta^\circ=\frac1d\,\bigl((J-J_f)\,dy+(I-I_f)\cdot d\psi\bigr),
\]
and let $q:\mathbb V\to\mathbb V^\circ$ be the inverse of the change \eqref{eq:fc-wide}
followed by the projection of the lifted strong angles to the torus.
\begin{enumerate}[label=\textup{(\alph*)},leftmargin=*]
\item The map $q$ is a surjective local diffeomorphism, injective on the set\/
$|x|<\frac12$, and $q^*\vartheta^\circ=\vartheta_{\mathrm w}+d\,(R_{\mathrm w}/d)$. Two points of\/
$\mathbb V$ have the same image if and only if they are of the form $(Y,j,x,P)$ and
\[
 \bigl(Y+\partial_JI_*(J_f+dj,E)\cdot\mathsf m,\ j,\ x+\mathsf m,\ P\bigr),\qquad
 \mathsf m\in\Z^l .
\]
\item $\Xi=\Xi^\circ\circ(q\times\id)$ with an injective map\/ $\Xi^\circ=\Xi_0\circ\Phi$,
and $(\mathbb V^\circ,\vartheta^\circ,d,\Xi^\circ)$ is a reduced chart of\/ $\Reg$ with
$c_\Xi=d$ whose Hamiltonian $K^\circ$ satisfies $K^\circ\circ(q\times\id)=K$.
\item The objects $(q\times\id)\circ\imath$, $(q\times\id)(\mathcal N)$, the sign $\sigma=1$,
the functions\/ $\mathsf h$, $g$ and\/ $\mathfrak G+d^{-1}R_{\mathrm w}\circ\imath$, the maps
$(q\times\id)\circ\mathsf W^s$, $(q\times\id)\circ\mathsf W^u$ and the numbers of\/
$\mathfrak F(E)$ form a fold chart with the reduced chart of\/ \textup{(b)}. Its restricted
system, its step and the action\/ $\mathsf L_0$ of the step are those of\/
$\mathfrak F(E)$, and the same holds for the twist charts of
Lemma~\textup{\ref{lem:fc-window}}.
\end{enumerate}
\end{lemma}

\begin{proof}
(a) The change \eqref{eq:fc-wide} is a diffeomorphism of the lifted variables, and the
projection is a covering; the injectivity was shown in the proof of
Lemma~\ref{lem:fc-average}. The formula for $q^*\vartheta^\circ$ is
\eqref{eq:fc-wide-form}. Two points of the lift with the same image under the projection
have the same $(I,J)$, hence the same $(j,P)$, and their angles $\psi$ differ by an integer
vector\/ $\mathsf m$, their angles $y$ by an integer; by \eqref{eq:fc-wide} their
coordinates $x$ differ by\/ $\mathsf m$ and their coordinates $Y$ by
$\partial_JI_*(J)\cdot\mathsf m$ modulo one. (b) The maps\/ $\Phi$ and\/ $\Xi_0$ are defined
on the torus of the angles and are injective. The identity for the action form in the
proof of Lemma~\ref{lem:fc-average}, with $\vartheta_{\mathrm w}+d(R_{\mathrm w}/d)$ replaced by
$q^*\vartheta^\circ$, is \eqref{eq:ring-reduced} for\/ $\Xi^\circ$, with the closed form
$J_f\,dy+I_f\cdot d\psi-(c_0/d)\,ds$ and the function $\sigma_\lambda$, which are defined on
the torus; the Hamiltonian $\mathcal H$ is a function on the torus, so $K$ is the
composition of a function $K^\circ$ with $q\times\id$. (c) Since $\rho\le\frac13$, the map
$q\times\id$ is a diffeomorphism of the tube onto its image, which sends the solutions of
the system of $K$ to solutions of the system of $K^\circ$, because $q^*d\vartheta^\circ
=d\vartheta_{\mathrm w}$. Hence \ref{T2r}--\ref{T4r} are inherited; for the converse part of \ref{T4r}
and for \ref{T3r} a solution in the image of the tube is lifted to the tube. By (a),
\[
 \bigl((q\times\id)\circ\imath\bigr)^*\bigl(\vartheta^\circ-K^\circ\,ds\bigr)
 =\imath^*\bigl(\vartheta_{\mathrm w}-K\,ds\bigr)+d\bigl(d^{-1}R_{\mathrm w}\circ\imath\bigr),
\]
which is \ref{T1r} with the new function\/ $\mathfrak G$. The restricted system is
determined by\/ $\mathsf h$ and $g$, which are not changed.
\end{proof}

From now on a fold chart is considered on the torus of the angles whenever solutions
which leave the tube are involved; the variables $(Y,j,x,P)$ are then local coordinates,
defined up to the identifications of\/ \textup{(a)}.

\subsection{Localization}\label{ss:fc-inner}
The graph is constructed on the whole strip, where the free term of the eliminated pairs is
of the size $\xi_{\mathrm w}$. On the inner strip the free term is much smaller, and the graph
at a point is determined, up to an exponentially small error, by the free term along the
solution through this point during a time in which the solution does not leave the inner
strip. We need an elementary interpolation inequality.

\begin{lemma}[interpolation]\label{lem:fc-interp}
Let $b\ge1$ and $\ell\ge1$ be integers. There is a number $C$, depending only on $b$ and
$\ell$, with the following property. Let $u$ be a real function of class $C^{b+1}$ on an open
set of\/ $\R^\ell$ which contains the closed Euclidean ball $B$ of radius $1$ around a point
$x_0$, and assume that $|u|\le\varepsilon$ on $B$, where $0<\varepsilon\le1$, and that the
differential of order $b+1$ of $u$ is bounded by $A$ on $B$. Then for $0\le i\le b$ the
differential of order $i$ of $u$ at $x_0$ satisfies
\[
 \bigl\|D^iu(x_0)\bigr\|\le C\,(1+A)\,\varepsilon^{(b+1-i)/(b+1)} .
\]
\end{lemma}

\begin{proof}
First let $\ell=1$ and $x_0=0$. Let $\tau=\varepsilon^{1/(b+1)}\in(0,1]$ and $t_q=q/b$,
$0\le q\le b$. Taylor's formula gives
\[
 u(\tau t_q)=\sum_{i=0}^b\frac{u^{(i)}(0)\,\tau^i}{i!}\,t_q^i+R_q,\qquad
 |R_q|\le\frac{A\,\tau^{b+1}}{(b+1)!} .
\]
The matrix $(t_q^i)_{0\le q,i\le b}$ is a Vandermonde matrix with different nodes; let $C_b$
be the norm of its inverse with respect to the maximum norms. Then
$|u^{(i)}(0)|\tau^i/i!\le C_b(\varepsilon+A\tau^{b+1})=C_b(1+A)\varepsilon$, which is the
assertion. For $\ell\ge1$ let $v$ be a unit vector and $\varphi(t)=u(x_0+tv)$,
$|t|\le1$; then $|\varphi|\le\varepsilon$, $|\varphi^{(b+1)}|\le A$ and
$\varphi^{(i)}(0)=D^iu(x_0)[v,\dots,v]$. On the finite-dimensional space of symmetric
$i$-linear forms on $\R^\ell$ the supremum of\/ $|Q[v,\dots,v]|$ over the unit vectors $v$
is a norm, by the polarization identity, hence it is equivalent to the operator norm, with
a constant depending on $i$ and $\ell$.
\end{proof}

Let\/ $\mathfrak F(E)$ be the fold chart of Proposition~\ref{prop:fc-chart}. On the graph we
use the graph coordinates $(Y,j)$. A solution of the system of the chart which lies on the
graph satisfies, by \eqref{eq:fc-K}, $\partial_jN=d\,\partial_JN$ and
$\partial_jG=d\,\partial_J\tilde G$,
\begin{equation}\label{eq:fc-graph-motion}
 \dot Y=\mathsf h'(j)+d\,\mathcal A(s,Y,j),\qquad\dot j=-\mathcal B(s,Y,j),
\end{equation}
where, with $J=J_f(E)+dj$ and $\zeta=\mathsf Z(s,Y,j)$,
\begin{equation}\label{eq:fc-AB}
 \mathcal A=\bigl(\partial_JN+\partial_J\tilde G\bigr)(s,Y,J,\zeta,E),\qquad
 \mathcal B=\partial_Y\tilde G(s,Y,J,\zeta,E) .
\end{equation}
By Lemma~\ref{lem:fc-average}(c) and Proposition~\ref{prop:fc-chart}(b) the functions
$\mathcal A$, $\mathcal B$ are bounded in $C^{r+2}(Y,j,\xi)$ by a constant $C_h$, and\/
$|\mathcal B|\le\xi_{\mathrm w}$. We put
\begin{equation}\label{eq:fc-delta}
 \delta=\eta+\bar d+\exp\Bigl(-\frac{\mu_Lh}d\Bigr),
\end{equation}
where $\mu_L$ is the number of \eqref{eq:fc-L0}. Note that $\delta\ge\bar d\ge d$.

\begin{lemma}[localization]\label{lem:fc-inner}
There is a constant $C_h$ such that, under the hypotheses of
Proposition~\textup{\ref{prop:fc-chart}} and with $\xi_{\mathrm w}\le\frac12$, for every
$E\in\cI_{2d}$ and all $s$:
\begin{enumerate}[label=\textup{(\alph*)},leftmargin=*]
\item $|\mathsf Z(s,Y,j)|\le C_h\delta$ for\/ $|j|\le2h/d$;
\item $|\mathcal A(s,Y,j)|+|\mathcal B(s,Y,j)|\le C_h\delta$ for\/ $|j|\le2h/d$;
\item $|\Psi_s(a,p)-(a,p)|+|g(s,a,p)|\le C_h\delta$ for\/ $|p|\le2h/d-1$;
\item for every $E_0\in\cI$ and every integer $0\le i\le r$, the
norms in $C^i$ of the functions\/ $\mathsf Z$, $\mathcal A$, $\mathcal B$ on the set
$|j|\le2h/d-1$, $|\xi|\le1$, and of\/ $\Psi_s-\id$ and $g$ on the set $|p|\le2h/d-2$,
$|\xi|\le1$, are at most $C_h\,\delta^{(r+1-i)/(r+1)}$.
\end{enumerate}
\end{lemma}

\begin{proof}
(a) We use the system \eqref{eq:hyp-cut} of the proof of Theorem~\ref{thm:hyp}, extended in
$j$ as in the proof of Lemma~\ref{lem:fc-normal}, in the notation of
Theorem~\ref{thm:graph}: the central variables are $c=(Y,j,e,\xi)$ and $y=\zeta$, and the
graph is $\mathsf Z(s,w)=Z(s,w,e,\xi)$ for $e=\epsilon_2/\epsilon^0_2$. Let $(s_0,w_0)$ be a
point with $w_0=(Y_0,j_0)$, $|j_0|\le2h/d$, and let $u(s)=(c(s),\zeta(s))$ be the solution of
Theorem~\ref{thm:graph}(a) with $c(s_0)=(w_0,e,\xi)$. By Theorem~\ref{thm:graph}(b) it lies
on the graph, $\zeta(s)=\mathsf Z(s,w(s))$, and $|\zeta(s)|\le\frac12\rho$ for all $s$. The
velocity of $j$ in the extended system is $-\varphi(|\zeta|/\rho)\,\partial_YG$, multiplied
by a cut-off of $j$, so $|\dot j|\le\xi_{\mathrm w}\le1$. Hence, with $J(s)=J_f+dj(s)$ and
$T=2h/d$,
\[
 |J(s)-J_f|\le|J(s_0)-J_f|+d\,|s-s_0|\le4h\qquad(|s-s_0|\le T),
\]
and on this set no modification has been made by the extension. The components $\zeta_\pm$
of $\zeta(s)$ in the invariant splitting of $L_0$ satisfy, for every $s$, the second and the
third equations of \eqref{eq:LP}:
\[
 \zeta_-(s)=\int_{-\infty}^se^{(s-\tau)L_-}R_-(\tau,u(\tau))\,d\tau,\qquad
 \zeta_+(s)=-\int_s^\infty e^{(s-\tau)L_+}R_+(\tau,u(\tau))\,d\tau .
\]
At $\zeta=0$ the function $R_\pm$ is the component of\/ $\mathbb J\partial_\zeta G(s,w,0)$,
since the other terms of \eqref{eq:hyp-cut} vanish at $\zeta=0$. By
Lemma~\ref{lem:fc-average}(d), $|R_\pm(\tau,c(\tau),0)|\le\varrho_{\mathrm{in}}
:=C_h(\eta+\bar d)$ for $|\tau-s_0|\le T$. For all $\tau$,
$|R_\pm(\tau,u(\tau))|\le B_R$ with a constant $B_R$ depending only on the constants of
Theorem~\ref{thm:hyp}, and $|R_\pm(\tau,c,\zeta)-R_\pm(\tau,c,0)|\le\epsilon|\zeta|$, where
$\epsilon\le\epsilon_0=\mu_L/(16(k+3)M_L)$ is the Lipschitz constant of Step~2. Let
$D=\sup_{|\tau-s_0|\le T}e^{-\mu_L|\tau-s_0|/2}|\zeta(\tau)|$. For $|s-s_0|\le T$, splitting
the
integral at $s_0-T$ and using \ref{N1},
\[
 |\zeta_-(s)|\le\frac{M_L\varrho_{\mathrm{in}}}{\mu_L}
 +M_L\epsilon\int_{s_0-T}^se^{-\mu_L(s-\tau)}|\zeta(\tau)|\,d\tau
 +\frac{M_LB_R}{\mu_L}\,e^{-\mu_L(s-s_0+T)} .
\]
Since $|\tau-s_0|\le|s-s_0|+(s-\tau)$, the middle term is at most
$M_L\epsilon D\,e^{\mu_L|s-s_0|/2}\int_0^\infty e^{-\mu_Lv/2}dv
=(2M_L\epsilon/\mu_L)\,D\,e^{\mu_L|s-s_0|/2}$. Moreover
$\mu_L(s-s_0+T)+\frac12\mu_L|s-s_0|\ge\frac12\mu_LT$ for $|s-s_0|\le T$. The same bounds hold
for $\zeta_+$, with the integral split at $s_0+T$. Multiplying by
$e^{-\mu_L|s-s_0|/2}$ and taking the supremum we get, since $2M_L\epsilon/\mu_L\le\frac18$,
\[
 |\zeta(s_0)|\le D\le\frac87\Bigl(\frac{M_L\varrho_{\mathrm{in}}}{\mu_L}
 +\frac{M_LB_R}{\mu_L}\,e^{-\mu_Lh/d}\Bigr)\le C_h\delta ,
\]
in the norms of Step~2, which are equivalent to the Euclidean norm with constants depending
on $L_0$.

(b) Since $N(0;J,E)=0$ and $\partial_\zeta N(0;J,E)=0$ for all $J$, also
$\partial_JN(0)=0$ and $\partial_J\partial_\zeta N(0)=0$, so
$|\partial_JN(\zeta)|\le C_{\mathrm w}|\zeta|^2$. By \eqref{eq:fc-inner-G},
$|\partial_J\tilde G|+|\partial_Y\tilde G|\le C_h(\eta+\bar d)+C_h|\zeta|$ at the points
$(s,Y,J,\zeta)$ with $|J-J_f|\le4h$. With (a) this gives (b).

(c) We use the construction of Step~4 of the proof of Theorem~\ref{thm:hyp}, at fixed
$(s,\xi)$. Let\/ $\mathfrak p_w=P\cdot d_wx$ be the form on the graph, $\zeta=(x,P)=\mathsf Z$.
Its coefficients are bounded by $|\mathsf Z|\,\|\partial_w\mathsf Z\|\le C_h\delta$ at
the points with $|j|\le2h/d$, and the form $d_w\mathfrak a+\tau d_w\mathfrak p_w$ is
$(1+\beta)\,dj\wedge dY$ with
$|\beta|\le2l\,\|\mathsf Z\|_{C^1}^2\le2l\,C^2\xi_{\mathrm w}^2\le\frac12$, by
Proposition~\ref{prop:fc-chart}(b) and its last assertion. Hence the fields\/
$\mathsf X_\tau$ of \eqref{eq:hyp-U} satisfy $|\mathsf X_\tau|\le C_h\delta$ there, while
$|\mathsf X_\tau|\le2l\,C^2\xi_{\mathrm w}^2\le\frac12$ everywhere. A point with $|p|\le2h/d-1$ is moved
by
the flow of these fields, for $0\le\tau\le1$, by less than one, so it stays in the set
$|j|\le2h/d$, and $|\Psi_\tau(a,p)-(a,p)|\le C_h\delta$. In \eqref{eq:hyp-b}, each term of
$b_\tau$ contains a factor $P$ or $\mathsf X_\tau$, and the other factors are bounded by
\eqref{eq:hyp-Z}; hence $|b_\tau|\le C_h\delta$ at the points with $|j|\le2h/d$. The function
$Q=N(\mathsf Z;J)+G(s,w,\mathsf Z)$ satisfies $|Q|\le C|\mathsf Z|^2+|G(s,w,0)|+C|\mathsf
Z|\le C_h\delta$
there, by (a) and \eqref{eq:fc-inner-G}. Since
$\widehat{\mathcal H}=\mathsf h+Q\circ\Psi_1-\int_0^1b_\tau\circ\Psi_\tau\,d\tau$ and $g$ is
$\widehat{\mathcal H}-\mathsf h$, we obtain (c).

(d) By Proposition~\ref{prop:fc-chart}(b) and the bounds for $\mathcal A$, $\mathcal B$, all
these functions are bounded in $C^{r+1}$ in the respective variables, including $\xi$, by a
constant $C_h$. The unit ball around a point of the set in question, in the variables
$(Y,j,\xi)$ or $(a,p,\xi)$, lies in the set where (a)--(c) hold, for all values of $\xi$ with
$|\xi|\le2$, the angles being lifted. Lemma~\ref{lem:fc-interp} with $b=r$, applied to
these functions divided by a constant $C_h$ which bounds them and their quotients by
$\delta$, with $\varepsilon=\min(1,\delta)$, gives (d).
\end{proof}

\subsection{The end strips}\label{ss:fc-ends}
Near the cuts, the working edges and the reserve edges the twist of the edge does not vanish,
and the fold chart restricts to twist charts. Let
\begin{equation}\label{eq:fc-b0}
 b_f=\tfrac12\min\bigl\{|\partial_J\Omega(J,E)|:\ \tfrac12H\le|J-J_f(E)|\le5H,\
 E\in\cI_0'\bigr\} ;
\end{equation}
by Lemma~\ref{lem:fc-widths}(a)(ii), $b_f\ge\frac14c_*H>0$.

The number $b_f$ becomes known only with $H$, that is, after the design data, while the
twist bound $b_0$ of Section~\ref{ss:edges-stations} enters conditions on the design data
\textup{(}condition \ref{O2}\textup{)}. Therefore near a fold the statements of
Section~\ref{sec:dyn-edges} are used with the twist bound $b_f$ in place of $b_0$. Let
$u_f>0$ and a compact interval\/ $\cI_u$ which contains $E_*$ in its interior be chosen
after the old part and the routes, that is, after the steps \ref{I3}, \ref{II3},
respectively \ref{I4}--\ref{III4}, of the preparation, and before the strengths, such that
for $E\in\cI_u$ the points of the continued arc with\/ $|J-J_f(E)|\le u_f$ are interior
points of the arc, $\partial^2_J\Omega$ does not vanish at them, none of them is a node or,
for $n=3$, an exceptional point of the arc in the sense of Section~\ref{ss:three-edges},
and the twist $\partial_J\Omega$ does not vanish at the points of the continued segments
of the two routes \textup{(}Proposition~\ref{prop:continuation}\textup{)} which lie outside
the sets\/ $|J-J_f(E)|<\frac12u_f$ of all the folds. This is possible: the fold point is not
a node, $c(E_*)\ne0$, and for $n=3$ the fold point is not exceptional, while the
exceptional points are determined by the routes and by the spectrum of the design
polynomial, which are known before the strengths; on the level $E_*$ the twist vanishes
on the segments of the routes only at their fold points, since the other points of the
segments are regular \textup{(}Definition~\ref{def:segment}, Lemma~\ref{lem:edge}\textup{)};
these are interior points of the segments \textup{(}\ref{R3}\textup{)}, the fold points
continue to unique fold points of the continued segments
\textup{(}Proposition~\ref{prop:continuation}(c)\textup{)}, and the segments depend
continuously on $E$, so that the last property holds for a short interval\/ $\cI_u$, by
compactness. Whether the twist vanishes does not depend on the clock chart, since a change
of the clock multiplies it by a positive factor \textup{(}Lemma~\ref{lem:clock-change}\textup{)};
its minimum over the parts of the continued segments outside these sets, in the finitely
many clock charts of the stations and over $E\in\cI_u$, is the twist bound $b_0$ of
Part~VI, which is therefore positive \textup{(}condition \ref{O7}\textup{)}. We assume that\/
$\cI_0'\subset\cI_u$, that the half-width of the strip satisfies $6H\le u_f$, which is one
more upper bound for $H$ of the kind of \eqref{eq:fc-H}, and, for $n\ge4$, that the radius
$\rho_{\mathrm n}$ of the step \ref{IV4} is so small that the balls of radius
$3\rho_{\mathrm n}$ around the nodes do not meet the sets\/ $|J-J_f(E)|\le u_f$,
$E\in\cI_u$. Then\/ $|\partial_J\Omega|$ increases with\/
$|J-J_f(E)|$ on each side of the fold point, so that
\[
 |\partial_J\Omega(J,E)|\ge2b_f\qquad\text{for }\tfrac12H\le|J-J_f(E)|\le u_f .
\]
A \emph{station near the fold} is a station in the sense of
Definition~\ref{def:edges-station} at a point of the arc with\/
$\frac12H\le|J-J_f(E)|\le u_f$, with the twist bound $b_f$ in place of $b_0$ and with the
accuracy $\xi^{\mathrm f}_{\mathrm e}$ in place of $\xi_{\mathrm e}'$, where
$\xi^{\mathrm f}_{\mathrm e}$ is the smallest of the numbers $\xi_{\mathrm e}'$ of
Corollary~\ref{cor:edges-passage} and of Propositions~\ref{prop:edges-neighbours}
and~\ref{prop:edges-clock} for the twist bound $b_f$, and of the number which is fixed in
the proof of Proposition~\ref{prop:fc-ends}(c) below. It depends on the design data, on
the clock charts of the routes and on $H$. All the statements of Section~\ref{sec:dyn-edges} hold for the stations near the
fold, with these numbers, because they are proved for an arbitrary twist bound.

For $\varepsilon=\pm1$ and $\kappa\in\{1,2,\frac52\}$ let
\[
 J_{\kappa,\varepsilon}=J_f(E)+\varepsilon\kappa H,\qquad
 p_{\kappa,\varepsilon}=\frac{\varepsilon\kappa H}d,\qquad
 \sigma_{\kappa,\varepsilon}=\sign\partial_J\Omega(J_{\kappa,\varepsilon},E)
 =\varepsilon\,\sign c(E),
\]
the last equality by Lemma~\ref{lem:fc-widths}(a)(ii). The point of the arc $\hat\seg(E)$
with the weak action $J_{1,\varepsilon}$ is denoted by $p_b^\varepsilon$; the two points
$p_b^\pm$ are the cuts. The widths introduced so far and the two bounds for the twist are
shown in Figure~\ref{fig:fold-widths}.

\input{figures/fig-fold-widths}

\begin{lemma}[two charts at a cut]\label{lem:fc-transition}
Let the hypotheses of Proposition~\textup{\ref{prop:fc-chart}} hold,
and let the edge chart of a station near the fold at $p_b^\varepsilon$ be taken in the clock
chart $M$. Let
$(Y_e,j_e,\psi,P_e)$ be its variables, after the shift of the momenta, and $(Y,j,x,P)$ those of
the reduced chart of Lemma~\textup{\ref{lem:fc-average}}. On the set where\/ $|j_e|\le10$,
$|P_e|\le1$ and $\psi$ lies in the $1$-neighbourhood of the saddle
$\psi^{\mathrm d}_\circ(p_b^\varepsilon)$ of the station on the lift,
\[
 j=j_e+\frac{\varepsilon H}d+\varrho_1,\qquad P=P_e+\varrho_2,\qquad
 x=\psi-\psi^{\mathrm d}_\circ(p_b^\varepsilon)+c_x+\varrho_3,\qquad Y=Y_e+c_Y+\varrho_4,
\]
where $c_x$, $c_Y$ are constants, $|c_x|\le C_{\mathrm w}\xi_{\mathrm c}$, and the functions
$\varrho_i$ and their first derivatives are bounded by
$C_{\mathrm w}(d+\xi^{\mathrm f}_{\mathrm e})+C_h\bar d$.
\end{lemma}

\begin{proof}
Let $J_b=J_{1,\varepsilon}$, $I_b=I_*(J_b)$, $L_b=\partial_JI_*(J_b)$ and
$\psi_b=\psi^{\mathrm d}_\circ(p_b^\varepsilon)$. The station chart is given by
\eqref{eq:edge-variables} at $u_b=J_b$ with $\psi_*=\psi_b$, followed by the shift of the
momenta of Lemma~\ref{lem:frozen}. By Proposition~\ref{prop:edge-field} this shift is
bounded by $C\,d\,\sigma_b$ in $C^{r+1}$, with a constant $C$ depending only on the design
data and on the chart. The harmonics which it removes are those of the wide list\/
$\mathsf S_{\mathrm w}$: for $n=3$ the point $p_b^\varepsilon$ is an ordinary point in the
sense of Proposition~\ref{prop:three-edges}(a), at which all the harmonics of\/ $\mathsf P$
except those of\/ $\Gamma_\Pi$ are removed; for $n\ge4$ it lies in the tube\/ $\mathsf T'$
outside the balls of radius $2\rho_{\mathrm n}$ around the nodes
\textup{(}Lemma~\ref{lem:fc-widths}(a)(iv)\textup{)}, where by
Lemma~\ref{lem:higher-V1}(a) only the harmonics of $V_0$ which are not in\/ $\Gamma_\Pi$
are removed \textup{(}Proposition~\ref{prop:higher-edges}(b)(i)\textup{)}. Their divisors
$\delta_k(J_b,E)$ are at least $2c_{\mathrm w}$ in absolute value by
Lemma~\ref{lem:fc-widths}(a)(iii), so $d\,\sigma_b\le\bar d/(2c_{\mathrm w})$ by
\eqref{eq:sigma-b}, and the shift and its first derivatives are bounded by $C\bar d$, which
is absorbed in the term $C_h\bar d$ below. The chart of
Lemma~\ref{lem:fc-average} is \eqref{eq:fc-wide} applied after the change $\Phi$, which
moves the actions and the angles by at most $C_h\lambda$ in $C^1$; in the units $d$ this is
$C_h\lambda/d=C_h\bar d$. It remains to compare \eqref{eq:edge-variables} and
\eqref{eq:fc-wide} at the same point $(\psi,y,I,J)$. We have
$j=(J-J_f)/d=j_e+\varepsilon H/d$. Next
$dP-d\,P_e=I_b+L_b(J-J_b)-I_*(J)=O(d^2j_e^2)$, which is $O(d)$ with its first derivatives
on the set in question. Further $x=\psi-\psi_\circ(J,E)$ and
$\psi_\circ(J,E)=\psi_\circ(J_b,E)+O(d|j_e|)$, and
$|\psi_\circ(J_b,E)-\psi_b|\le C_{\mathrm w}\xi_{\mathrm c}$ by
Lemma~\ref{lem:fc-average}(a); we put $c_x=\psi_b-\psi_\circ(J_b,E)$. Finally
\[
 Y-Y_e=\bigl(\partial_JI_*(J)-L_b\bigr)\cdot(\psi-\psi_*)+L_b\cdot(\psi_b-\psi_*)
 -d\,P\cdot\partial_J\psi_\circ(J),
\]
where the first term is $O(d|j_e|)$, because $\psi-\psi_*$ is bounded, the second is a
constant $c_Y$ and the last is $O(d)$. The first derivatives are estimated in the same way.
\end{proof}

\begin{proposition}[the end strips]\label{prop:fc-ends}
Assume the hypotheses of Proposition~\textup{\ref{prop:fc-chart}}. There
is
a number $\xi_{\mathrm f}'\in(0,\min(\xi_{\mathrm f},b_f)]$, depending only on the design data
and on $H$, such that if\/ $\xi_{\mathrm w}\le\xi_{\mathrm f}'$, $\bar C_h\bar d\le\xi_{\mathrm
f}'$ and
$30\,d\le H$, then for every $E\in\cI_{2d}$ the following holds.
\begin{enumerate}[label=\textup{(\alph*)},leftmargin=*]
\item \emph{Twist charts.} For $\varepsilon=\pm1$ and $\kappa\in\{1,2,\frac52\}$ the
inequalities $b_f\le\sigma_{\kappa,\varepsilon}\mathsf h''\le\mathsf t_+$ hold on the
interval\/ $|p-p_{\kappa,\varepsilon}|<15$, and Lemma~\textup{\ref{lem:fc-window}} with this
interval and the sign $\sigma_{\kappa,\varepsilon}$ gives a twist chart\/
$\mathfrak T_{\kappa,\varepsilon}$ of class $C^{r+1}$ in $\Reg$.
Lemma~\textup{\ref{lem:ring-gf}}
applies to it with the intervals of radii $13$ and $11$ around
$\tilde p_{\kappa,\varepsilon}=\sigma_{\kappa,\varepsilon}p_{\kappa,\varepsilon}$ and with
$p_0=\tilde p_{\kappa,\varepsilon}$.
\item \emph{Rings.} The chart\/ $\mathfrak T_{\kappa,\varepsilon}$ has a ring\/
$\fA_{\kappa,\varepsilon}$ whose edges are circles of Theorem~\textup{\ref{thm:ring-kam}} with
$\epsilon\le\frac18$ and with centres in $\tilde
p_{\kappa,\varepsilon}+[-\frac{21}4,-\frac{19}4]$
and $\tilde p_{\kappa,\varepsilon}+[\frac{19}4,\frac{21}4]$. The classes $\tilde c$ with
$|\tilde c-\tilde p_{\kappa,\varepsilon}|\le3$ are $\frac12$-inner classes of this ring, the
gap condition \eqref{eq:ring-gap} holds with $\delta_g=1$, and, with
$\Omega_{\kappa,\varepsilon}=\Omega(J_{\kappa,\varepsilon},E)$ and
$\Omega'_{\kappa,\varepsilon}=\partial_J\Omega(J_{\kappa,\varepsilon},E)$,
\begin{equation}\label{eq:fc-ends-rot}
 \bigl|\rot(\tilde c)-\Omega_{\kappa,\varepsilon}
 -d\,|\Omega'_{\kappa,\varepsilon}|\,(\tilde c-\tilde p_{\kappa,\varepsilon})\bigr|
 \le\tfrac18\,d\,b_f\qquad(|\tilde c-\tilde p_{\kappa,\varepsilon}|\le3).
\end{equation}
\item \emph{Common anchors at the cuts.} Let $E\in\cI$, let\/ $\Reg$ satisfy the periodic
exclusions, and let
a station near the fold at the cut $p_b^\varepsilon$ be given, with the clock chart $M$. Then for every
rational number $M_1/q$ in lowest terms with
$|M_1/q-\Omega_{1,\varepsilon}|<d\,|\Omega'_{1,\varepsilon}|$ the minimizing cycle of the type
$(M_1,q)$ of the station chart and the minimizing cycle of the same type of\/
$\mathfrak T_{1,\varepsilon}$ coincide, and this cycle is an anchor of the station and the
anchor of an interior class $\tilde c$ of a rational plateau of\/ $\mathfrak T_{1,\varepsilon}$
with $|\tilde c-\tilde p_{1,\varepsilon}|<2$. In particular the station and the chart\/
$\mathfrak T_{1,\varepsilon}$ have common anchors.
\item \emph{Working and reserve edges; the fold ring.} The step $f$ of\/ $\mathfrak F(E)$ has
invariant circles $\Gamma^{\mathrm w}_\pm$ and $\Gamma^{\mathrm r}_\pm$ which are graphs
$p=p_\circ+u(a)$ with $|p_\circ-p_{2,\pm1}|\le\frac14$, respectively
$|p_\circ-p_{5/2,\pm1}|\le\frac14$, and $\|u\|_{C^1}\le\frac18$, on which $f$ is
topologically conjugate to a rotation by an irrational number. The closed annulus\/ $\fA_f$
between $\Gamma^{\mathrm w}_-$ and\/ $\Gamma^{\mathrm w}_+$, the \emph{fold ring}, is
invariant under $f$ and $f^{-1}$, and so are the annuli between $\Gamma^{\mathrm r}_\pm$ and\/
$\Gamma^{\mathrm w}_\pm$.
\end{enumerate}
\end{proposition}

The fold ring, its edges and the rings at the two cuts are shown in
Figure~\ref{fig:fold-ring}.

\input{figures/fig-fold-ring}

\begin{proof}
(a) On the interval $|p-p_{\kappa,\varepsilon}|<15$ we have
$\frac12H\le|J-J_f(E)|\le\frac52H+15d\le5H$, since $30d\le H$. By \eqref{eq:fc-h},
$\sigma_{\kappa,\varepsilon}\mathsf h''\ge2b_f-C_{\mathrm w}d\bar d\ge b_f$, because
$C_{\mathrm w}d\bar d\le\bar C_h\bar d\le\xi_{\mathrm f}'\le b_f$, and $|\mathsf h''|\le\mathsf
t_+$
by Proposition~\ref{prop:fc-chart}(a). The interval lies in\/
$\mathsf P_f$ with a margin, so Lemma~\ref{lem:fc-window} applies. The third derivative
of\/ $\tilde{\mathsf h}$ is bounded by $C_{\mathrm w}$, and $\|g\|_{C^3}\le C\xi_{\mathrm w}$;
so Lemma~\ref{lem:ring-gf} applies for small $\xi_{\mathrm f}'$.

(b) We apply Theorem~\ref{thm:ring-kam} to the restricted Hamiltonian of\/
$\mathfrak T_{\kappa,\varepsilon}$ twice, with $p_1=p_2=\tilde p_{\kappa,\varepsilon}-5$ and
$p_1=p_2=\tilde p_{\kappa,\varepsilon}+5$, with $\varrho=\frac14$, the twist bounds $b_f$,
$\mathsf t_+$, the bound $C_{\mathrm w}$ for $\tilde{\mathsf h}''$ in $C^{k_{\mathrm K}}$,
$\gamma_{\mathrm K}=\frac12$ and $\epsilon=\frac18$; since $r+1\ge k_{\mathrm K}$, its
threshold is a bound for $C\xi_{\mathrm w}$, which defines a part of $\xi_{\mathrm f}'$. The
sets
of centres have measure at least $\frac14$, so they are not empty. The classes in question
are at distance at least $\frac74$ from the centres. The gap condition is a smallness
condition on $\|\mathsf r\|_{C^1}\le C\xi_{\mathrm w}$. By
Proposition~\ref{prop:ring-classes}(b),
$|\rot(\tilde c)-d\,\tilde{\mathsf h}'(\tilde c)|\le2d\sqrt{\mathsf t_+C\xi_{\mathrm w}}$, and
by
\eqref{eq:fc-h},
$d\,\tilde{\mathsf h}'(\tilde c)=d\,\mathsf h'(\sigma_{\kappa,\varepsilon}\tilde c)
=\Omega(J_{\kappa,\varepsilon}+\sigma_{\kappa,\varepsilon}d(\tilde c-\tilde
p_{\kappa,\varepsilon}))
+O(d\,\bar d)$, which is
$\Omega_{\kappa,\varepsilon}+d\,|\Omega'_{\kappa,\varepsilon}|(\tilde c-\tilde
p_{\kappa,\varepsilon})
+O(d^2+d\,\bar d)$. This gives \eqref{eq:fc-ends-rot} if $\xi_{\mathrm f}'$ is small with
respect to $b_f$, because $d\le\bar d$, $\bar C_h\bar d\le\xi_{\mathrm f}'$ and
$\xi_{\mathrm w}\le\xi_{\mathrm f}'$.

(c) We verify the hypotheses of Lemma~\ref{lem:common-inside} for the first chart\/
$\mathfrak T_{1,\varepsilon}$ and the station ring $\fA_2=\fA(p_b^\varepsilon)$ of the second
chart\/ $\mathfrak T(p_b^\varepsilon)$. Both times are $d$ times the clock, so the sections
$s=0$ of the two graphs lie in one section of the level, on which the two steps are the same
return map. The suspension of $\fA_2$ consists of points with $|p_e|\le\frac{21}4+\frac18$ in
the second chart, and by Proposition~\ref{prop:edges-chart}(a) they satisfy $|j_e|\le6$,
$|\psi-\psi^{\mathrm d}_\circ(p_b^\varepsilon)|+|P_e|\le C\xi^{\mathrm f}_{\mathrm e}$. By
Lemma~\ref{lem:fc-transition}, in the chart of Lemma~\ref{lem:fc-average} they satisfy
$|j-\varepsilon H/d|\le7$ and
$|\zeta|\le C_{\mathrm w}(d+\xi^{\mathrm f}_{\mathrm e}+\xi_{\mathrm c})+\bar C_h\bar d$, which is less than
the
radius $\rho$ of the tube if $\xi^{\mathrm f}_{\mathrm e}$ is small \textup{(}this is the last of the
conditions which define the accuracy of the stations near the fold\textup{)}, if $\xi_{\mathrm w}$ and
$\bar C_h\bar d$ are small, and if $d$ is small. Since $\|\Psi_s-\id\|\le C\xi_{\mathrm w}^2$, the
corresponding solutions stay in the tube of\/ $\mathfrak T_{1,\varepsilon}$ for all times;
by \ref{T3r} they lie on its graph, over $|\tilde p-\tilde p_{1,\varepsilon}|\le9$. So\/
$\fA_2$ lies in the first chart. The map $\tau$ of Section~\ref{ss:common-clock} is the
composition of the parametrization of the station graph, which is $C\xi^{\mathrm f}_{\mathrm e}$-close in
$C^1$ to $(a_e,p_e)\mapsto(Y_e,\sigma_{1,\varepsilon}p_e)$ by
Proposition~\ref{prop:ring-normal} \textup{(}recall
$\sigma_{1,\varepsilon}=\sign\Omega'_{1,\varepsilon}$\textup{)}, of the transition of
Lemma~\ref{lem:fc-transition}, of $\Psi_0^{-1}$ and of the change $p\mapsto\tilde p$. Hence
$\tau$ differs from the translation $(a_e,p_e)\mapsto(a_e+c_Y,p_e+\tilde p_{1,\varepsilon})$ by
at most $C_{\mathrm w}(d+\xi^{\mathrm f}_{\mathrm e}+\xi_{\mathrm w})+\bar C_h\bar d$ in $C^1$. Thus the edges
of\/
$\fA_2$, which are graphs with slopes at most $\frac18$, are mapped to graphs over the angle
$a$, and the numbers of Lemma~\ref{lem:common-inside}(a) are $\varepsilon_\tau=1$ and
$k_\tau=0$: the lifts of both steps are close to the translation of the angle by
$\Omega_{1,\varepsilon}$.

By \eqref{eq:edges-rot} the rotation numbers of the classes $c_e\in[-2,2]$ of the station
cover the interval of radius $\frac{15}8d|\Omega'_{1,\varepsilon}|$ around
$\Omega_{1,\varepsilon}$, the station point having the weak action $J_{1,\varepsilon}$; by
\eqref{eq:fc-ends-rot} the same holds for the classes $\tilde c$ with
$|\tilde c-\tilde p_{1,\varepsilon}|\le2$ of\/ $\mathfrak T_{1,\varepsilon}$. Let $M_1/q$ be as
in the statement. It is the rotation number of a class in $[-2,2]$ of the station and of a
class $\tilde c$ with $|\tilde c-\tilde p_{1,\varepsilon}|\le2$, by the continuity of the
rotation number, and these classes are $\frac12$-inner. Moreover, every class $c_e\in[-2,2]$
of the station with $\rot(c_e)=M_1/q$ satisfies
$d|\Omega'_{1,\varepsilon}|\,|c_e|<d|\Omega'_{1,\varepsilon}|+\frac18db_f$ by
\eqref{eq:edges-rot} for the twist bound $b_f$, hence $|c_e|<\frac98$, since
$|\Omega'_{1,\varepsilon}|\ge2b_f$;
by the monotonicity of the rotation number the whole plateau of $M_1/q$ in this chart lies in
$(-\frac98,\frac98)$, and in the same way the plateau of $M_1/q$ in\/
$\mathfrak T_{1,\varepsilon}$ lies in the set $|\tilde c-\tilde p_{1,\varepsilon}|<\frac98$.
The
number $M_1/q$ lies strictly between the rotation numbers of the edges of\/ $\fA_2$, which are
$\Omega_{1,\varepsilon}\pm5d|\Omega'_{1,\varepsilon}|$ up to
$\frac14d|\Omega'_{1,\varepsilon}|$.
By Lemma~\ref{lem:common-inside}(c) the two minimizing cycles of the type $(M_1,q)$ coincide.
By Proposition~\ref{prop:ring-classes}(c) the hypothesis $(\mathrm U_{M_1/q})$ holds in both
charts, so by Proposition~\ref{prop:tw-plateau}(a) each of the two plateaux is a nondegenerate
interval, which lies in the indicated set; its interior classes are interior classes of a
rational plateau in $(-2,2)$, respectively in $|\tilde c-\tilde p_{1,\varepsilon}|<2$, and the
common cycle is their anchor.

(d) For $\kappa\in\{2,\frac52\}$, Theorem~\ref{thm:ring-kam}, applied to\/
$\mathfrak T_{\kappa,\varepsilon}$ as in (b) but with $p_1=p_2=\tilde p_{\kappa,\varepsilon}$,
gives invariant circles of the step of\/ $\mathfrak T_{\kappa,\varepsilon}$ with centres within
$\frac14$ of $\tilde p_{\kappa,\varepsilon}$ and with $\epsilon=\frac18$; by
Lemma~\ref{lem:fc-window} this step is $f$ written in
$(a,\tilde p)$, so these circles are invariant graphs of $f$ in the coordinates $(a,p)$,
with the stated properties. The circles lie in $\R\times\mathsf P'$, where $f$ is defined
by Lemma~\ref{lem:fc-step}, whose hypothesis $\epsilon_g\le\frac12$ holds by the last
assertion of Proposition~\ref{prop:fc-chart}. An annulus bounded by two disjoint invariant circles is invariant
under $f$ and $f^{-1}$, by the argument given after Definition~\ref{def:ring}: $f$ maps
each boundary circle onto itself, and the image of the interior is connected, open, disjoint
from the boundary circles, and has both of them in its closure.
\end{proof}

The stations near the fold at the cuts, taken with the clock chart $M$ of the fold chart,
are the \emph{end stations} of the fold. By (c) their anchors in the
indicated range of rotation numbers are anchors of the fold chart, so the chains of
Part~VI along the edge on both sides of the fold end at cycles which lie in the fold ring,
on the graph of the fold chart \textup{(}Figure~\ref{fig:fold-ring}\textup{)}.

\subsection{The central normal form}\label{ss:fc-centre}
The canonization of Theorem~\ref{thm:hyp} moves the angle by an amount which is small but
not small compared with $d^2$. Since the normal form near the fold point concerns the angular
displacement divided by $d^2$, it is written in coordinates which keep the angle $Y$ of the
graph coordinates and change only the momentum. Let
\begin{equation}\label{eq:fc-D}
 (\Psi_0^{-1})^*(dp\wedge da)=D(Y,j)\,dj\wedge dY,\qquad
 p_c(Y,j)=\int_0^jD(Y,v)\,dv ,
\end{equation}
on the set $|j|<4H/d-2$. The \emph{central coordinates} of a point of the section $s=0$ of
the graph with the graph coordinates $(Y,j)$ are $(Y,p_c(Y,j))$; let
$\tau_c(a,p)=(Y,p_c(Y,j))$ with $(Y,j)=\Psi_0(a,p)$. For a point with the graph coordinates
$(Y,j)$ we denote by $(Y_1,j_1)$ the graph coordinates of its image under the step, the angle
being lifted as in Definition~\ref{def:fc-chart}, and by $(Y_1,p_{c,1})$ its central
coordinates.

\begin{proposition}[the central normal form]\label{prop:fc-centre}
Assume the hypotheses of Proposition~\textup{\ref{prop:fc-chart}} and
$\xi_{\mathrm w}\le\frac12$. There are constants $C$, depending only on the design data, and
$C_t$, depending on the design data, on the final representative and on $h$ but not on $\eta$
and $d$, such that for every $E\in\cI_{2d}$:
\begin{enumerate}[label=\textup{(\alph*)},leftmargin=*]
\item $|D-1|\le C\xi_{\mathrm w}^2$ and\/ $\frac12\le D\le\frac32$; the map $\tau_c$ is an
area-preserving diffeomorphism of
class $C^r$ from the annulus $\T\times(-4H/d+3,4H/d-3)$ onto its image, homotopic to the
identity, and the step written in the central coordinates is exact on the annulus
$\T\times(-4H/d+4,4H/d-4)$.
\item \emph{The twist on the strip.} For\/ $|j|\le4H/d-4$,
\begin{equation}\label{eq:fc-twist}
 \bigl|\partial_jY_1-d\,\partial_J\Omega(J_f+dj,E)\bigr|\le C_t\,d^2,\qquad
 \bigl|\partial_YY_1-1\bigr|+\bigl|\partial_jj_1-1\bigr|+\bigl|\partial_Yj_1\bigr|\le C_t\,d .
\end{equation}
Consequently, with $R_0=2C_t/c_*+1$, for $R_0\le|j|\le4H/d-4$ the derivative
$\partial_jY_1$ has the sign of $c(E)\,j$ and\/ $|\partial_jY_1|\ge\frac12c_*d^2|j|$; the
derivative of $Y_1$ with respect to $p_c$ at fixed $Y$, which is $\partial_jY_1/D$, has the
same sign and the absolute value at least $\frac13c_*d^2|j|$.
\item \emph{The normal form.} Let $R\ge1$, $d\le h/(R+4)$, and let $E_0\in\cI$. In the
variables $(Y,p_c,\xi)$, $\xi=(E-E_0)/d$, on the set
$|p_c|\le R$, $|\xi|\le1$,
\begin{equation}\label{eq:fc-centre}
 Y_1=Y+\omega(E)+d^2\Bigl(a_0(E)+\tfrac12\,c(E)\,p_c^2+e_1\Bigr),\qquad p_{c,1}=p_c+e_2,
\end{equation}
where $a_0(E)=\partial_Jm(J_f(E),E)$, so that\/ $|a_0|\le C_{a_0}:=C_{\mathrm
w}/\vartheta$,
and
\begin{equation}\label{eq:fc-e}
 \|e_1\|_{C^{k_{\mathrm F}+1}(Y,p_c,\xi)}+\|e_2\|_{C^{k_{\mathrm F}+1}(Y,p_c,\xi)}
 \le C_R\,\delta^{1/(r+1)} ,
\end{equation}
with a constant $C_R$ depending on $R$, on the design data, on the final representative and
on $h$, but not on $\eta$ and $d$. Moreover\/
$\|\tau_c-\id\|_{C^{k_{\mathrm F}+1}(a,p,\xi)}\le C_R\,\delta^{1/(r+1)}$ on the set
$|p|\le R+1$, $|\xi|\le1$.
\end{enumerate}
\end{proposition}

\begin{proof}
(a) $D$ is the Jacobian of\/ $\Psi_0^{-1}$, so $|D-1|\le C\|\Psi_0-\id\|_{C^1}\le
C\xi_{\mathrm w}^2$,
and $D$ is of class $C^r$. Since $\|\Psi_0-\id\|_{C^1}\le\frac1{100}$ by the last assertion
of Proposition~\ref{prop:fc-chart}, the entries of the Jacobian matrix of\/ $\Psi_0$ differ
from those of the identity by at most $\frac1{100}$, so its determinant lies in
$[\frac{98}{100},\frac{103}{100}]$ and\/ $\frac12\le D\le\frac32$. The map
$(Y,j)\mapsto(Y,p_c)$ is a diffeomorphism onto its image, since $\partial_jp_c=D>0$, and $dp_c\wedge dY=D\,dj\wedge dY$; hence $\tau_c$ preserves the
area. It is homotopic to the identity, because $\Psi_0$ is close to the identity and
$p_c$ is homotopic to $j$ through $\int_0^j(1+\theta(D-1))\,dv$. The form
$\alpha=\tau_c^*(p_c\,dY)-p\,da$ is closed on the annulus. By Lemma~\ref{lem:fc-step}(b),
$f^*(p\,da+\alpha)-(p\,da+\alpha)=d\mathsf L_0+f^*\alpha-\alpha$, and the closed form
$f^*\alpha-\alpha$ is exact, because its integral over a circle $\gamma=\{p=\mathrm{const}\}$
is the difference of the integrals of $\alpha$ over $f(\gamma)$ and $\gamma$, which are
homotopic in the domain of $\alpha$ \textup{(}$f$ is isotopic to the identity through the maps
of the restricted system on $[0,s]$, $0\le s\le d$\textup{)}. Hence the step in the central
coordinates is exact.

(b) By \ref{T2r} the motion of the graph coordinates is \eqref{eq:fc-graph-motion}, with the
time $s\in[0,d]$. Let $\Pi(s)$ be the derivative of $(Y(s),j(s))$ with respect to the
initial point $(Y,j)$. Then $\Pi(0)=\id$ and
\[
 \Pi'=\begin{pmatrix}d\,\partial_Y\mathcal A&\mathsf h''(j(s))+d\,\partial_j\mathcal A\\
 -\partial_Y\mathcal B&-\partial_j\mathcal B\end{pmatrix}\Pi ,
\]
with coefficients bounded by $C_t$; hence $|\Pi(s)-\id|\le C_ts$ for $0\le s\le d$. The
$(1,2)$-entry gives
\[
 \partial_jY_1=\int_0^d\Bigl(\bigl(\mathsf h''(j(s))+d\,\partial_j\mathcal A\bigr)\Pi_{22}(s)
 +d\,\partial_Y\mathcal A\,\Pi_{12}(s)\Bigr)ds
 =d\,\mathsf h''(j)+O(C_td^2),
\]
because $|\mathsf h''(j(s))-\mathsf h''(j)|\le|\mathsf h'''|\,|j(s)-j|\le C\,d\cdot d$ and
$|\Pi_{22}-1|\le C_td$. By \eqref{eq:fc-h}, $d\,\mathsf h''(j)=d\,\partial_J\Omega(J)+O(d^2)$.
The other entries are estimated in the same way. By Lemma~\ref{lem:fc-widths}(a)(ii),
$\partial^2_J\Omega$ has a constant sign, that of $c(E)$, on the strip, so
$\partial_J\Omega(J_f+dj)$ has the sign of $c(E)j$ and absolute value at least $c_*d|j|$;
for $|j|\ge R_0$ we have $c_*d\,|j|\ge2C_td$, hence
$|\partial_jY_1|\ge c_*d^2|j|-C_td^2\ge\frac12c_*d^2|j|$, and $\partial_jY_1$ has the sign of
$c(E)\,j$.
Finally $\frac12\le D\le\frac32$ by (a), and $\partial_jY_1/D$ is the derivative with respect to
$p_c$ at fixed $Y$, because $\partial_jp_c=D$.

(c) The set $|j|\le R+3$ lies in the set $|j|\le h/d-1$. Integrating
\eqref{eq:fc-graph-motion} and using \eqref{eq:fc-h} we write
\[
 \frac{Y_1-Y-\omega}{d^2}=j^2\,\mathsf w(j)+\partial_Jm(J)+\mathsf E_1+\langle\mathcal
 A\rangle,
 \qquad j_1-j=-\int_0^d\mathcal B\,ds,
\]
where $J=J_f+dj$,
$\mathsf w(j)=\int_0^1(1-v)\,\partial^2_J\Omega(J_f+vdj,E)\,dv$ \textup{(}Taylor's formula for
$\Omega(J)-\omega$, since $\partial_J\Omega(J_f)=0$\textup{)},
\[
 \mathsf E_1=\frac1{d^2}\int_0^d\bigl(\mathsf h'(j(s))-\mathsf h'(j)\bigr)\,ds,\qquad
 \langle\mathcal A\rangle=\frac1d\int_0^d\mathcal A(s,Y(s),j(s))\,ds ,
\]
and the integrals are taken along the solution of \eqref{eq:fc-graph-motion}. We put
$a_0=\partial_Jm(J_f,E)$ and
\[
 e_1^{\mathrm g}=j^2\bigl(\mathsf
 w(j)-\tfrac12c\bigr)+\bigl(\partial_Jm(J)-\partial_Jm(J_f)\bigr)
 +\mathsf E_1+\langle\mathcal A\rangle ,
\]
so that $(Y_1-Y-\omega)/d^2=a_0+\frac12cj^2+e_1^{\mathrm g}$. We estimate the terms on the set
$|j|\le R+3$, $|\xi|\le1$, in $C^{b}$, $b=k_{\mathrm F}+2\le r-10$; the derivatives with
respect to $j$ and $\xi$ of functions of $J_f(E)+dj$ and $E$ carry the factor $d$. First,
$\mathsf w(j)-\frac12c=O(d|j|)$ and $\partial_Jm(J)-\partial_Jm(J_f)=O(d|j|/\vartheta)$, with
their derivatives, so these terms are at most $C_R\bar d$. Next, $j(s)-j=-\int_0^s\mathcal B$,
and on the set in question $|\mathsf h''|\le|\partial_J\Omega(J)|+Cd\bar d\le C_Rd$, since
$\partial_J\Omega(J_f)=0$; together with the bounds for $\Pi$ and its derivatives this gives
$\|\mathsf E_1\|_{C^b}\le d^{-2}\cdot d\cdot C_Rd\cdot C_hd=C_Rd$. Finally, by
Lemma~\ref{lem:fc-inner}(d), $\|\mathcal A\|_{C^b}+\|\mathcal B\|_{C^b}\le
C_h\delta^{(r+1-b)/(r+1)}$
on $|j|\le2h/d-1$, and the solution of \eqref{eq:fc-graph-motion} depends on the initial
point and on $\xi$ through a map bounded in $C^b$; hence
$\|\langle\mathcal A\rangle\|_{C^b}+d^{-1}\|j_1-j\|_{C^b}\le C_R\,\delta^{(r+1-b)/(r+1)}$.
Since
$\delta\ge\bar d$ and $\delta\le1$ for small $\eta$ and $d$, we obtain
$\|e_1^{\mathrm g}\|_{C^b}+d^{-1}\|j_1-j\|_{C^b}\le C_R\,\delta^{1/(r+1)}$.

By Lemma~\ref{lem:fc-inner}(d), applied to $\Psi_0-\id$ with the order $b+1$, and by the
formula for the derivative of the inverse map, the function $D-1$ is at most
$C_h\delta^{(r-b)/(r+1)}$ in $C^b$ on the set $|j|\le R+3$, and so is
$(p_c-j)/(R+3)$. Hence the change $(Y,j)\mapsto(Y,p_c)$ and its inverse
$j=p_c+\varrho(Y,p_c)$ differ from the identity by at most $C_R\delta^{1/(r+1)}$ in $C^b$, and
the set $|p_c|\le R$ corresponds to a subset of $|j|\le R+1$. Substituting,
\[
 e_1=e_1^{\mathrm g}+\tfrac12c\,\bigl(j^2-p_c^2\bigr),\qquad
 e_2=(j_1-j)+(p_c-j)(Y_1,j_1)-(p_c-j)(Y,j),
\]
and both are at most $C_R\delta^{1/(r+1)}$ in $C^{b-1}=C^{k_{\mathrm F}+1}$. The bound for
$a_0$ is that of Lemma~\ref{lem:fc-average}(a). The last assertion follows from
$\tau_c-\id=\bigl((\Psi_0-\id)_1,\ (p_c-j)\circ\Psi_0+(\Psi_0-\id)_2\bigr)$ and
Lemma~\ref{lem:fc-inner}(d).
\end{proof}

\begin{remark}[on the statement]\label{rem:fc-centre}
\begin{enumerate}[label=\textup{(\arabic*)},leftmargin=*]
\item The central coordinates and the graph coordinates have the same angle, so they have the
same vertical lines $\{Y=\mathrm{const}\}$; the twist in (b) is therefore the twist of the
exact map of (a) on the whole strip. In the coordinates $(a,p)$ of the fold chart we do not
have such estimates: the canonization moves the angle by an amount bounded only by
$C\xi_{\mathrm w}^2$ on the strip and by $C_h\delta$ near the fold point, and neither is small
compared with $d^2$.
\item The number $a_0$ does not depend on the angle: all the terms of the angular velocity
which depend on the angles are small on the inner strip, and $a_0$ is the derivative of the
part $m$ of the Hamiltonian which depends on $J$ only. Its bound $C_{a_0}$ is known
after the design data and, for $n\ge4$, after $\vartheta$; it does not depend on the sector
and on the amplitude.
\item By (b) and (c) the twist of the step in the central coordinates is
$d^2c(E)\,p_c+O(C_Rd^2\delta^{1/(r+1)})$ for $|p_c|\le R$, and it has the sign of
$c(E)\,j$ with the absolute value at least $\frac13c_*d^2|j|$ for $R_0\le|j|\le4H/d-4$, the
latter with a constant fixed before $\eta$ and $d$.
\end{enumerate}
\end{remark}

\begin{remark}[the order of the choices]\label{rem:fc-order}
The numbers of this section are chosen in the following order, which is compatible with
Theorems~\ref{thm:prep-three} and~\ref{thm:prep-higher}.
\begin{enumerate}[label=\textup{(\arabic*)},leftmargin=*]
\item After the design data: the numbers of Lemma~\ref{lem:fc-widths}(a), the final
constant $C_{\mathrm w}$ of Lemma~\ref{lem:fc-average}, the widths $\rho_\psi,\rho_P$, the
number $\rho_1\le\frac13$ of the fold, which is fixed in \ref{O12}, and the thresholds
$\xi_{\mathrm f}$, $\rho$, $C$, $\mu_f$, $C_f$, $r_f$ of Proposition~\ref{prop:fc-chart},
with $\xi_{\mathrm f}=\min\{\xi_0,1/(10C),1/(2C\sqrt l)\}$; then the wide width $H$ with
\eqref{eq:fc-H}, $6H\le u_f$ and the conditions of \ref{O8}, the twist bound $b_f$, the
accuracy $\xi^{\mathrm f}_{\mathrm e}$ of the stations near the fold and the threshold
$\xi_{\mathrm f}'$ of Proposition~\ref{prop:fc-ends}. For $n=3$ this is done after the steps
\ref{I3}--\ref{IV3} and before the corrections \ref{VI3}; for $n\ge4$ after the steps
\ref{I4}--\ref{V4} and before the accuracy \ref{VI4}. In the list of
Section~\ref{ss:fin-order} these numbers are fixed at the end of the stage \ref{fin-S2},
which for $n=3$ is also before the cuts \ref{V3}. The twist bound $b_0$ of Part~VI is not
restricted by this section: it is fixed before the strengths, as the minimum of the twist
outside the sets\/ $|J-J_f(E)|<\frac12u_f$, and near the folds it is replaced by $b_f$
\textup{(}condition \ref{O7}\textup{)}.
\item The conditions $C_{\mathrm w}\xi_{\mathrm c}\le\min(1,\frac1{21}\epsilon^0_1,
\frac13\xi_{\mathrm f}')$ are upper bounds for the coefficients of the corrections in
\ref{VI3}, respectively for the accuracy $\xi_{\mathrm a}$ in \ref{VI4}. In the same way
every other condition $\xi_{\mathrm w}\le\xi'$ on the wide error, with a threshold $\xi'$
known after $H$ \textup{(}in Propositions~\ref{prop:fc-ends} and~\ref{prop:fx-passage} and in
Section~\ref{ss:fx-ends}\textup{)}, is imposed in three parts, according to
\eqref{eq:fc-xiw}: $C_{\mathrm w}\xi_{\mathrm c}\le\frac13\xi'$ here,
$C_{\mathrm w}\eta\le\frac13\xi'$ on the sector and $\bar C_h\bar d\le\frac13\xi'$ on the
amplitude \textup{(}item (4)\textup{)}. The same steps,
together with the last one, make the errors of the edge charts at the points with\/
$\frac12H\le|J-J_f(E)|\le u_f$ smaller than $\xi^{\mathrm f}_{\mathrm e}$. Indeed, for $n=3$
these points are ordinary points in the sense of Proposition~\ref{prop:three-edges}\,(a),
if\/ $\rho_F$ is smaller than the distance from them to the exceptional points, and the
error of the edge chart at them is at most
$C_0(\|\mathsf W\|+\|B_*\|\,\|w-w_*\|)+C_F\sqrt\lambda$; for $n\ge4$ they lie outside the
balls of radius $2\rho_{\mathrm n}$ around the nodes, and by
Proposition~\ref{prop:higher-edges}\,(b)(i) the error is at most
$C(\xi_{\mathrm a}+d/\vartheta+\lambda/\vartheta)$. The constants $C_0$ and $C$ depend on the
design data only, and the strengths do not enter these bounds otherwise.
\item After the spectrum of the final representative is known, that is, after the spectra of
the corrections in \ref{VI3}, respectively after the step \ref{X4}: the inner width $h$, the
number $c_h$ and the interval\/ $\cI_{\mathsf S_{\mathrm f}}$, and then the constants $C_h$,
among them the fixed constant $\bar C_h$ of \eqref{eq:fc-xiw}, $C_t$ and $C_R$. They do not
depend on the coefficients of the corrections beyond the bound $\xi_{\mathrm c}\le1$. The
bound $C_{a_0}=C_{\mathrm w}/\vartheta$ of $a_0$ is known earlier, after the design data and,
for $n\ge4$, after $\vartheta$ \textup{(}Remark~\ref{rem:fc-centre}(2)\textup{)}.
\item In the last step \ref{VII3}, respectively \ref{XI4}: first the sector, so that
$C_{\mathrm w}\eta\le\frac13\xi_{\mathrm f}'$, $C_{\mathrm w}\eta\le\frac13\xi'$ for the other
thresholds $\xi'$ of item (2), $\eta\le\frac12\delta_1$ with the number $\delta_1$ defined
after \eqref{eq:ft-eta}, and $\eta$ is below the other thresholds of the later sections which
concern it; then the interval\/ $\cI\subset\cI^+\cap\cI^\times$ \textup{(}with the
interval\/ $\cI^\times$ of Section~\ref{ss:fe-setting}\textup{)}, so that
$7C_{\mathrm w}|\cI|\le\frac13\epsilon^0_1$, \eqref{eq:fe-density} and the conditions of
Proposition~\ref{prop:fx-passage} on the length of\/ $\cI$ hold; and finally the amplitude, so
that $\lambda\le\lambda_h$, $\cI_{3d}\subset\cI^+\cap\cI^\times$,
$21C_{\mathrm w}d\le\frac13\epsilon^0_1$, $d\le h$, $30d\le H$,
$\bar C_h\bar d\le\frac13\xi_{\mathrm f}'$, $\bar C_h\bar d\le\frac13\xi'$ for the
thresholds $\xi'$ of item (2), $d\le h/(R+4)$ for the numbers $R$ used later,
$\bar d+e^{-\mu_Lh/d}\le\frac12\delta_1$, and the other conditions on $d$ of the later
sections hold. Then $\xi_{\mathrm w}\le\xi_{\mathrm f}'$, $\xi_{\mathrm w}\le\xi'$ and
$\delta\le\delta_1$.
\end{enumerate}
The constants of Propositions~\ref{prop:fc-chart} and~\ref{prop:fc-ends} and the bound
$C_{a_0}$ for $a_0$ are thus fixed before the sector is narrowed and before $d$ tends to
zero, while $\delta=\eta+\bar d+e^{-\mu_Lh/d}$ tends to zero afterwards, $h$ being fixed. No
new condition restricts the preceding choices.
\end{remark}

\begin{remark}[the order of smoothness]\label{rem:fc-O1}
The construction requires $k_0\ge r+9$ with $r=\max(k_{\mathrm K},k_{\mathrm F})+12$, see
\eqref{eq:fc-r}: Lemma~\ref{lem:level-F} and Lemma~\ref{lem:fc-homological} lose three
derivatives, Theorem~\ref{thm:hyp} uses $r+6$ derivatives of the Hamiltonian of the chart and
gives the chart of class $C^{r+1}$, and the interpolation of Lemma~\ref{lem:fc-inner}(d) gives
the errors of Proposition~\ref{prop:fc-centre} in $C^{k_{\mathrm F}+1}$ with a positive power
of $\delta$. Accordingly, condition \ref{O1} of Section~\ref{ss:dyn-order} is strengthened:
the order of the real norms is
\[
 k_0=\max(k_{\mathrm K},k_{\mathrm F})+40 ,
\]
and the charts of the folds are used with $r=\max(k_{\mathrm K},k_{\mathrm F})+12$. This
condition is imposed in step \ref{VII4} of Theorem~\ref{thm:prep-higher} through the norm in
which $V_2$ approximates $V_1$, and it costs nothing for $n=3$, where all the functions are
analytic.
\end{remark}
}{}
\IfFileExists{sections/42-fold-tuning.tex}{\section{The tuned ring of a fold}\label{sec:fold-tuning}

At a fold point the twist of the step vanishes, and an invariant circle with a prescribed
Diophantine rotation number exists only on special levels. In this section we apply
Theorem~\ref{thm:km-fold} to the central normal form of Proposition~\ref{prop:fc-centre}. The
parameter of that theorem is the energy itself: on the level $E=g(\beta+d^2z)$ the fold
frequency is $\beta+d^2z$, so the number $z$ appears in the angular row exactly as in the
theorem, and the circle which the theorem gives is an invariant circle of the actual step on
the level $g(\beta+d^2z(\beta))$ (Theorem~\ref{thm:ft-circle}). Near this \emph{central
circle} we construct area preserving coordinates in which the twist of the step has the sign
of $c\,r$ on both sides up to the circle itself (Proposition~\ref{prop:ft-sign}), and we show
that the circle is approximated from both sides by invariant circles on which the step is
conjugate to irrational rotations (Proposition~\ref{prop:ft-approx}). The results are
collected in Theorem~\ref{thm:ft-ring}, which is what Sections~\ref{sec:fold-energy}
and~\ref{sec:barrier} use.

\subsection{Setting}\label{ss:ft-setting}
We fix a fold as in Section~\ref{ss:fc-setting}, with the functions $J_f$, $\omega$, $c$ of
\eqref{eq:fc-fold}, $g=\omega^{-1}$, the widths $H$ and $h$, the interval\/ $\cI$ and the
fold charts\/ $\mathfrak F(E)$, $E\in\cI_{2d}$, of Proposition~\ref{prop:fc-chart}, with the
steps $f=f_E$. Let $q$ and the compact interval\/ $\cI^\times$ be those of
Section~\ref{ss:fe-setting}, and
\[
 \mathsf B=\omega(\cI)\cap\cD_q ,\qquad \gamma_q=\frac1q ;
\]
thus $\mathsf B\subset\cD(\gamma_q)$ \textup{(}Definition~\ref{def:km-dioph}\textup{)}. The
functions $J_f$, $\omega$, $c$ are real-analytic on a neighbourhood of\/ $\cI^\times$
\textup{(}they are defined there together with $\omega$\textup{)}, and $\omega'\ne0$
on\/ $\cI^\times$.

\emph{Standing assumptions.} The hypotheses of Propositions~\ref{prop:fc-chart},
\ref{prop:fc-ends} and~\ref{prop:fc-centre} hold, the latter with the number $R$ fixed
in \eqref{eq:ft-R} below; in particular $d\le h/(R+4)$ and $30d\le H$. Moreover
$\cI_{3d}\subset\cI^\times$. Since $\xi_{\mathrm w}\le\xi_{\mathrm f}$, the last assertion of
Proposition~\ref{prop:fc-chart} gives
\begin{equation}\label{eq:ft-xiw}
 C\,\xi_{\mathrm w}\le\tfrac1{10},
\end{equation}
where $C\ge1$ is the constant of Proposition~\ref{prop:fc-chart}(b); so no further condition
on the wide error is needed here \textup{(}its three parts are made small in \ref{O9} and in
the last step, Remark~\ref{rem:fc-order}\,(2), (4)\textup{)}. By
Propositions~\ref{prop:fc-chart} and~\ref{prop:fc-centre}(a),
\begin{equation}\label{eq:ft-Psi0}
 \|\Psi_0-\id\|_{C^1}\le\tfrac1{100},\qquad
 \epsilon_g=\sup_s\|g(s,\cdot)\|_{C^2}\le\tfrac1{10},\qquad
 \tfrac12\le D\le\tfrac32 ,
\end{equation}
where $g(s,\cdot)$ is the function of the fold chart in \ref{T1r} \textup{(}not to be
confused with $g=\omega^{-1}$\textup{)} and $D$ is the function of \eqref{eq:fc-D}.

\emph{Constants.} Let $c_*$ be the number of Lemma~\ref{lem:fc-widths}; by (a)(ii) of that
lemma $|c(E)|\ge c_*$ on\/ $\cI_0'$, so $c$ has a constant sign $\sigma_c$ on the
interval\/ $\cI^+\supset\cI_{3d}$. Let $C_*\ge c_*$ be a bound of $|c|$ on\/ $\cI^\times$, and
let $C_\omega\ge1$ be a number such that on the interval\/ $\omega(\cI^+\cap\cI^\times)$ the
derivatives of orders $1,\dots,k_{\mathrm F}+1$ of the functions $g$, $c\circ g$ and $a_0\circ g$ are
bounded by $C_\omega$, where $a_0(E)=\partial_Jm(J_f(E),E)$ is the number of
Proposition~\ref{prop:fc-centre}(c); such a number exists by the analyticity of $J_f$,
$\omega$, $c$ and by Lemma~\ref{lem:fc-average}(a), which bounds the derivatives of $m$ of
orders at most $r+7$ with respect to $(J,E)$ by $C_{\mathrm w}/\vartheta$ for $E\in\cI^+$;
the derivatives of $a_0$ of orders at most $k_{\mathrm F}+1$ involve those of $m$ of orders at most
$k_{\mathrm F}+2\le r+7$. The numbers $c_*$, $C_*$ depend only on the design data, and
$C_\omega$ depends on the design data, on $\vartheta$ and, through the interval\/ $\cI^+$, on
the final representative; all of them are known before the sector and the amplitude are
chosen. We also assume that
\begin{equation}\label{eq:ft-seg}
 \beta+d^2z\in\omega(\cI^+\cap\cI^\times)\qquad\text{for }\beta\in\omega(\cI),\ |z|\le Z ;
\end{equation}
this holds if $d$ is small, because\/ $\cI_{3d}\subset\cI^+\cap\cI^\times$ and
$\omega'\ne0$ on\/ $\cI^\times$. Let $C_t$ and $R_0=2C_t/c_*+1$ be the numbers of
Proposition~\ref{prop:fc-centre}(b), and put
\begin{equation}\label{eq:ft-R}
 R=\max\{14,\ 2R_0\},\qquad Z=C_{a_0}+4,\qquad
 C^\sharp=\max\{C_{a_0},\ 2C_\omega\},\qquad s=d^2,\qquad w=d^{3/2},
\end{equation}
where $C_{a_0}=C_{\mathrm w}/\vartheta$ is the bound of $|a_0|$ in
Proposition~\ref{prop:fc-centre}(c). Let $C_R$ be the constant of that proposition for this
$R$, and
\[
 \epsilon_{\mathrm c}=C_R\,\delta^{1/(r+1)} ;
\]
here $r$ is the order \eqref{eq:fc-r} of the fold charts, while elsewhere in this section
the letter $r$ denotes a radial coordinate. The \emph{constants of the data} are the numbers
$c_*$, $C_*$, $C^\sharp$ \textup{(}in the role of $C_a$\textup{)}, $R$, $Z$ and $\gamma_q$
\textup{(}in the role of $\gamma$\textup{)} of Theorem~\ref{thm:km-fold}. They are known
after the final representative and the inner width $h$ \textup{(}through $C_t$\textup{)},
before the sector and the amplitude are chosen. Let $\eta_1$, $C_F$ be the numbers of
Theorem~\ref{thm:km-fold} for these constants, and for $\eta\in(0,\eta_1]$ let $s_0(\eta)$,
$\epsilon_0(\eta)$ be its thresholds. The accuracy of the theorem is denoted by
$\eta_{\mathrm F}$ \textup{(}the letter $\eta$ of Section~\ref{sec:fold-chart} denotes the
deviation of the perturbation from the final representative\textup{)}; it is fixed in
\eqref{eq:ft-eta} below and depends only on the constants of the data.

\emph{The central coordinates and their errors.} For $E\in\cI_{2d}$ let $\tau_c=\tau_{c,E}$
be the central coordinates of Section~\ref{ss:fc-centre} and $F_E=\tau_c\circ f\circ
\tau_c^{-1}$ the step in these coordinates, lifted as in Definition~\ref{def:fc-chart}. For
a point $(Y,p_c)$ we write $F_E(Y,p_c)=(Y_1,p_{c,1})$. We use the annuli, in the coordinates
$(a,p)$,
\[
 \mathbb A_k=\T\times\bigl(-\tfrac{4H}d+k,\ \tfrac{4H}d-k\bigr)\quad(k=3,4),\qquad
 \mathbb A_{\mathrm r}=\T\times\bigl(-\tfrac{2H}d-1,\ \tfrac{2H}d+1\bigr).
\]
By Proposition~\ref{prop:fc-ends}(d) the fold ring\/ $\fA_{\mathrm f}$ lies in\/
$\T\times[-\frac{2H}d-\frac12,\frac{2H}d+\frac12]\subset\mathbb A_{\mathrm r}$, and
$\mathbb A_{\mathrm r}\subset\mathbb A_4$ since $H/d\ge30$. By Lemma~\ref{lem:fc-step}(a) and
\eqref{eq:ft-Psi0}, the step maps\/ $\mathbb A_4$ into\/ $\mathbb A_3$, and if $(Y,j)$ and
$(Y_1,j_1)$ are the graph coordinates of a point of\/ $\mathbb A_4$ and of its image, then
\begin{equation}\label{eq:ft-jdrift}
 |j_1-j|\le d\,\epsilon_g+2\|\Psi_0-\id\|_{C^0}\le\tfrac3{10},\qquad
 |j-p|\le\tfrac1{100}.
\end{equation}
Since $p_c(Y,j)=\int_0^jD(Y,v)\,dv$, by \eqref{eq:ft-Psi0}
\begin{equation}\label{eq:ft-pcj}
 \sign p_c=\sign j,\qquad\tfrac12|j|\le|p_c|\le\tfrac32|j| .
\end{equation}

\emph{The images of the annuli.} For $k=3,4$ the set\/ $\Psi_0(\mathbb A_k)$ contains all
the points with\/ $|j|<\frac{4H}d-k-\frac1{100}$. Indeed, for such a point $y_*=(Y_*,j_*)$
of the lifted plane the map $x\mapsto y_*-(\Psi_0(x)-x)$ sends the closed square
$\{x:|x-y_*|\le\frac1{100}\}$, in the maximum norm, which lies in the lift of\/
$\mathbb A_k$, into itself, and it is a contraction with the constant at most $\frac2{100}$
in this norm, by \eqref{eq:ft-Psi0}; its fixed point $x$ satisfies $\Psi_0(x)=y_*$. For
a fixed $Y$ the function $p_c(Y,\cdot)$ is increasing, so by \eqref{eq:ft-pcj} its values
on the interval\/ $|j|<\frac{4H}d-4-\frac1{100}$ cover the interval\/
$|p_c|<\frac{2H}d-3$. Since $H/d\ge30$ and $H/d\ge7h/d\ge R$, we get
\begin{equation}\label{eq:ft-bands}
 \tau_c(\mathbb A_3)\supset\tau_c(\mathbb A_4)\supset\T\times\bigl[-\tfrac Hd,\tfrac Hd\bigr]
 \supset\T\times[-R,R]
\end{equation}
in the coordinates $(Y,p_c)$.

\begin{remark}\label{rem:ft-centre}
\begin{enumerate}[label=\textup{(\arabic*)},leftmargin=*]
\item By Proposition~\ref{prop:fc-centre}(a) and its proof, for every $E\in\cI_{2d}$ the map
$\tau_c$ is an area preserving
diffeomorphism of\/ $\mathbb A_3$ onto its image, $\tau_c^*(dp_c\wedge dY)=dp\wedge da$, it is
homotopic to the identity, its lift commutes with the translation by $(1,0)$, and $F_E$ is
exact on the image of\/ $\mathbb A_4$. Below we use also statement (b) of that proposition
and statements (b), (d) of Proposition~\ref{prop:fc-ends}, which hold for every
$E\in\cI_{2d}$; statement (c) of Proposition~\ref{prop:fc-ends}, which is stated for
$E\in\cI$, is not used in this section.
\item By \eqref{eq:fc-centre}, for $E\in\cI_d$ and\/ $|p_c|\le R$
\[
 e_1=\frac{Y_1-Y-\omega(E)}{d^2}-a_0(E)-\frac12c(E)p_c^2,\qquad e_2=p_{c,1}-p_c ;
\]
all terms on the right are functions of $(Y,p_c,E)$, so $e_i=e_i(Y,p_c,E)$ does not depend
on the choice of $E_0$ in Proposition~\ref{prop:fc-centre}(c): by the last assertion of
Lemma~\ref{lem:fc-normal} and by Proposition~\ref{prop:fc-chart} the fold chart\/
$\mathfrak F(E)$, and with it the step, the map\/ $\Psi_0$, the function $D$ and the central
coordinates $\tau_{c,E}$, are the objects of the system on the level $E$ and do not depend
on $E_0$. Every $E\in\cI_d$ satisfies
$|E-E_0|\le d$ for some $E_0\in\cI$; in the variable $\xi=(E-E_0)/d$ the bound
\eqref{eq:fc-e} holds. Hence for all multi-indices with $|\alpha|+k\le k_{\mathrm F}+1$
\begin{equation}\label{eq:ft-dE}
 \bigl|\partial^\alpha_{(Y,p_c)}\partial_E^k e_i(Y,p_c,E)\bigr|\le d^{-k}\,
 \epsilon_{\mathrm c}\qquad(|p_c|\le R,\ E\in\cI_d) :
\end{equation}
a derivative with respect to the energy costs the factor $d^{-1}$.
\end{enumerate}
\end{remark}

\subsection{The tuned circle}\label{ss:ft-circle}
For $\beta\in\omega(\cI)$ and\/ $|z|\le Z$ let
\[
 E_{\beta,z}=g(\beta+d^2z),\qquad F_{\beta,z}=F_{E_{\beta,z}} .
\]
If\/ $C_\omega Zd\le1$, then $|E_{\beta,z}-g(\beta)|\le C_\omega Zd^2\le d$, so
$E_{\beta,z}\in\cI_d$, with $E_0=g(\beta)\in\cI$.

\begin{theorem}[the tuned circle]\label{thm:ft-circle}
Let $\eta_{\mathrm F}\in(0,\eta_1]$. There are a constant $C_1$, depending only on the
design data, on $\vartheta$, $R$ and $Z$, and a number $C_z\ge1$, depending only on the
constants of the data, such that the following holds if\/ $C_\omega Zd\le1$.
\begin{enumerate}[label=\textup{(\alph*)},leftmargin=*]
\item \emph{The family.} For $\beta\in\omega(\cI)$, $|z|\le Z$ and\/ $|p_c|\le R$,
\begin{gather*}
 F_{\beta,z}(Y,p_c)=\bigl(Y+\beta+d^2\,(z+A_\beta(Y,p_c,z)),\ p_c+B_\beta(Y,p_c,z)\bigr),\\
 A_\beta=a_\beta+\tfrac12c_\beta p_c^2+\tilde e_{1,\beta},\qquad B_\beta=\tilde e_{2,\beta},
\end{gather*}
with the numbers $a_\beta=a_0(g(\beta))$, $c_\beta=c(g(\beta))$ and functions
$\tilde e_{i,\beta}$ which satisfy all the hypotheses of Theorem~\ref{thm:km-fold} with
$s=d^2$, $w=d^{3/2}$, the constants of the data, the set\/ $\mathcal B=\mathsf B$, and
\begin{equation}\label{eq:ft-epsF}
 \epsilon_F=C_1\,\bigl(\epsilon_{\mathrm c}+d^2\bigr).
\end{equation}
\item \emph{The circle.} If moreover $d^2\le s_0(\eta_{\mathrm F})$ and
$C_1(\epsilon_{\mathrm c}+d^2)\le\epsilon_0(\eta_{\mathrm F})$, then for every
$\beta\in\mathsf B$ there are a number $z(\beta)\in(-Z,Z)$ and functions $u_\beta,v_\beta$ of
class $C^{541}$ on\/ $\T$ with the following properties, where
$E_\beta=g(\beta+d^2z(\beta))$, $X_\beta(\theta)=\theta+d^2u_\beta(\theta)$ and
$K_\beta=(X_\beta,v_\beta)$.
\begin{enumerate}[label=\textup{(\roman*)},leftmargin=*]
\item $E_\beta\in\cI_d$, $F_{E_\beta}\circ K_\beta=K_\beta(\cdot+\beta)$ and\/
$\langle u_\beta\rangle=0$. Hence the set\/ $\Gamma_0=\tau_c^{-1}(K_\beta(\R))$, where
$\tau_c=\tau_{c,E_\beta}$, is an invariant circle of the step $f$ of\/
$\mathfrak F(E_\beta)$, and $f$ on\/ $\Gamma_0$ is conjugate to the rotation by $\beta$;
$\beta$ is the rotation number of the lift $f$ on\/ $\Gamma_0$.
\item $|u_\beta|_{541}+|v_\beta|_{541}+|z(\beta)+a_0(g(\beta))|\le\eta_{\mathrm F}$.
\item \emph{Zero mean twist:} the function
$S_\beta=\partial_{p_c}A_\beta(K_\beta,z(\beta))/(X_\beta'X_\beta'(\cdot+\beta))$ satisfies
$\langle S_\beta\rangle=0$ and\/ $|S_\beta|_{540}\le C_F\eta_{\mathrm F}$.
\item \textup{(Z1)}: $|z(\beta)|\le C_z$ and\/
$|z(\beta)-z(\beta')|\le C_z\,d^{-3/2}\,|\beta-\beta'|$ for all $\beta,\beta'\in\mathsf B$.
\end{enumerate}
\end{enumerate}
\end{theorem}

\begin{proof}
(a) Let $\beta\in\omega(\cI)$, $|z|\le Z$ and $E=E_{\beta,z}$. Since $\omega(E)=\beta+d^2z$
exactly, \eqref{eq:fc-centre} gives the stated form of $F_{\beta,z}$ with
\begin{gather*}
 \tilde e_{1,\beta}(Y,p_c,z)=e_1(Y,p_c,E)+\bigl(a_0(E)-a_0(g(\beta))\bigr)
 +\tfrac12\bigl(c(E)-c(g(\beta))\bigr)p_c^2,\\
 \tilde e_{2,\beta}(Y,p_c,z)=e_2(Y,p_c,E),\qquad E=g(\beta+d^2z).
\end{gather*}
These functions are of period one in $Y$ and of class $C^{k_{\mathrm F}+1}$ on
$\Omega=\R\times[-R,R]\times[-Z,Z]$. We verify the hypotheses of Theorem~\ref{thm:km-fold}
one by one.

\emph{The model.} Since $g(\beta)\in\cI\subset\cI_0'$, $c_*\le|c_\beta|\le C_*$. The function
$a_\beta$ is a constant with $|a_\beta|\le C_{a_0}$, so
$\|a_\beta\|_{C^{k_{\mathrm F}}}\le C^\sharp$ and $\sup|a_\beta|\le Z-4$. For $\beta,\beta'\in
\omega(\cI)$, $|c_\beta-c_{\beta'}|+\|a_\beta-a_{\beta'}\|_{C^{k_{\mathrm F}-1}}\le2C_\omega
|\beta-\beta'|\le C^\sharp|\beta-\beta'|/w$, because $w\le1$.

\emph{The errors.} Let $\xi(z)=(g(\beta+d^2z)-g(\beta))/d$. Then $|\xi|\le C_\omega Zd\le1$
and $|\xi^{(k)}(z)|=d^{2k-1}|g^{(k)}(\beta+d^2z)|\le C_\omega d$ for $k\ge1$, and
$e_i(Y,p_c,E)=\hat e_i(Y,p_c,\xi(z))$, where $\hat e_i$ is the function of
Proposition~\ref{prop:fc-centre}(c) for $E_0=g(\beta)$, with
$\|\hat e_i\|_{C^{k_{\mathrm F}+1}}\le\epsilon_{\mathrm c}$. By the formula of Fa\`a di Bruno the
derivatives of order at most $k_{\mathrm F}+1$ of $(Y,p_c,z)\mapsto\hat e_i(Y,p_c,\xi(z))$ are bounded
by $C\epsilon_{\mathrm c}$, with $C$ depending on $k_{\mathrm F}$ and $C_\omega$. The function
$z\mapsto a_0(g(\beta+d^2z))-a_0(g(\beta))$ is bounded by $C_\omega d^2Z$, and its derivative
of order $k\ge1$ is $d^{2k}(a_0\circ g)^{(k)}(\beta+d^2z)$, bounded by $C_\omega d^2$; the
same holds for the term with $c$, multiplied by $p_c^2$, $|p_c|\le R$. Hence
$\sup_\beta\|(\tilde e_{1,\beta},\tilde e_{2,\beta})\|_{C^{k_{\mathrm F}}(\Omega)}\le
C(\epsilon_{\mathrm c}+d^2)$.

\emph{The Lipschitz dependence.} Let $\beta''\in\omega(\cI)$. For $\beta$ close to
$\beta''$ we write $e_i(Y,p_c,g(\beta+d^2z))=\check e_i(Y,p_c,\zeta(\beta,z))$, where
$\check e_i$ is the function of Proposition~\ref{prop:fc-centre}(c) for $E_0=g(\beta'')$ and
$\zeta(\beta,z)=(g(\beta+d^2z)-g(\beta''))/d$. Then
\[
 \partial_\beta\bigl[e_i(Y,p_c,g(\beta+d^2z))\bigr]=\partial_\xi\check e_i\cdot
 \frac{g'(\beta+d^2z)}d ,
\]
and the derivatives of $\partial_\beta\zeta=g'(\beta+d^2z)/d$ with respect to $z$ of order
$k$ are $d^{2k-1}g^{(k+1)}$. By the formula of Fa\`a di Bruno every derivative of order at
most $k_{\mathrm F}-1$ in $(Y,p_c,z)$ of the right-hand side is a sum of products of one derivative of
$\check e_i$ of order at most $k_{\mathrm F}$, of one factor $\partial_z^k\partial_\beta\zeta$, bounded
by $C_\omega/d$, and of factors $\partial_z^{k'}\zeta$, $k'\ge1$, bounded by $C_\omega d$.
Hence at $\beta=\beta''$ this derivative is bounded by $C\epsilon_{\mathrm c}/d$. In the same
way $\partial_\beta$ of the terms with $a_0$ and $c$ equals
$(a_0\circ g)'(\beta+d^2z)-(a_0\circ g)'(\beta)$, respectively the analogous expression times
$\frac12p_c^2$, which is bounded together with its derivatives by $C d^2$. The interval\/
$\omega(\cI)$ contains the segment between any two points of\/ $\mathsf B$, so by the mean
value theorem, for $\beta,\beta'\in\mathsf B$,
\[
 \|(\tilde e_{1,\beta}-\tilde e_{1,\beta'},\tilde e_{2,\beta}-\tilde e_{2,\beta'})
 \|_{C^{k_{\mathrm F}-1}(\Omega)}\le C\Bigl(\frac{\epsilon_{\mathrm c}}d+d^2\Bigr)|\beta-\beta'|
 \le C\bigl(\epsilon_{\mathrm c}+d^2\bigr)\frac{|\beta-\beta'|}{w},
\]
since $w/d=\sqrt d\le1$. With $C_1$ the largest of the constants $C$ above, \eqref{eq:ft-epsF}
bounds both the norms and the Lipschitz constants of the errors.

\emph{Exactness.} For every $z$ the map $F_{\beta,z}$ is the step of\/
$\mathfrak F(E_{\beta,z})$ in its central coordinates. By Remark~\ref{rem:ft-centre}(1) it
is area preserving and exact on the image of\/ $\mathbb A_4$, which contains the annulus
$\T\times[-R,R]$ of the coordinates $(Y,p_c)$ by \eqref{eq:ft-bands}; the primitive is a
function of class $C^1$ of period one in $Y$. So the family $F_{\beta,z}$, $|z|\le Z$, is
exact and area preserving in the sense of Definition~\ref{def:km-exact}. Finally
$\mathsf B\subset\cD(\gamma_q)$. This proves (a).

(b) Theorem~\ref{thm:km-fold} applies with $\eta=\eta_{\mathrm F}$ and gives $z(\beta)$,
$u_\beta$, $v_\beta$. Its statement (a) is $F_{\beta,z(\beta)}\circ K_\beta=K_\beta
(\cdot+\beta)$, which is (i), since $F_{\beta,z(\beta)}=F_{E_\beta}$. The curve $K_\beta$ is
the graph of $v_\beta\circ X_\beta^{-1}$; it lies in the band\/ $|p_c|\le\eta_{\mathrm F}$,
hence in $\tau_c(\mathbb A_4)$ by \eqref{eq:ft-bands}. So $\Gamma_0$ is a circle, invariant under $f$, and
the parameter $\theta$ conjugates $f|_{\Gamma_0}$ to the rotation by $\beta$; the first
coordinate of the $n$-th image of $K_\beta(\theta)$ is $X_\beta(\theta+n\beta)$, so the
rotation number of the lift $F_{E_\beta}$ on the curve is $\beta$; it is also the rotation
number of the lift of $f$ on\/ $\Gamma_0$, because the lift of $\tau_c$ moves the angle by a
bounded amount. Since $a_\beta$ is a constant,
$\Delta^{-1}(a_\beta-\langle a_\beta\rangle)=0$, and statement (b) of the theorem is (ii).
Statement (c) of the theorem is (iii). By (d) of the theorem with $w=d^{3/2}$ and by
$|z(\beta)|<Z$, (iv) holds with $C_z=\max\{Z,C_F,1\}$, which depends only on the constants of
the data.
\end{proof}

\begin{remark}\label{rem:ft-actual}
\begin{enumerate}[label=\textup{(\arabic*)},leftmargin=*]
\item The circle\/ $\Gamma_0$ is an invariant circle of the step of the \emph{actual}
system $H+F$ on the level $E_\beta$; no term is added to the field. The parameter $z$ of
Theorem~\ref{thm:km-fold} is not a correction of the map: it is the change of the energy,
which enters the angular row only through $\omega(E)=\beta+d^2z$, while the other changes of
the map with the energy are part of the errors $\tilde e_{i,\beta}$. The second unknown number
of the iteration, the auxiliary translation of the momentum, vanishes for the limit circle
by Lemma~\ref{lem:km-lambda}, because the step is exact. The energy $E_\beta$ lies in the
$2d$-neighbourhood of\/ $\cI$, as required in \ref{fe-Z2}.
\item By (ii), $z(\beta)$ is $\eta_{\mathrm F}$-close to $-a_0(g(\beta))$, and the central
circle is $\eta_{\mathrm F}$-close to $\{p_c=0\}$ in the central coordinates.
\item The errors of Proposition~\ref{prop:fc-centre} are estimated in $C^{k_{\mathrm F}+1}$,
but the proof of (a) uses only their derivatives of orders at most $k_{\mathrm F}$: the bound
of the errors in Theorem~\ref{thm:km-fold} is in $C^{k_{\mathrm F}}$, and its Lipschitz bound
is in $C^{k_{\mathrm F}-1}$, where one derivative with respect to $\beta$ is a derivative with
respect to the energy, which costs $d^{-1}$ by \eqref{eq:ft-dE}; since $w\le d$, the weight
$w=d^{3/2}$ absorbs this factor. The choice of the weight is explained in
Remark~\ref{rem:fe-weight}.
\end{enumerate}
\end{remark}

\subsection{The sign of the twist}\label{ss:ft-sign}
In this subsection $\beta\in\mathsf B$ is fixed, the hypotheses of
Theorem~\ref{thm:ft-circle}(b) hold, $E=E_\beta$, $F=F_{E_\beta}$, and we drop the index
$\beta$: $X=X_\beta$, $u=u_\beta$, $v=v_\beta$, $S=S_\beta$, $z=z(\beta)$. We assume
$\eta_{\mathrm F}\le\frac1{10}$ and $\epsilon_F\le1$. Let
\[
 \Psi(\theta,r)=\Bigl(X(\theta),\ v(\theta)+\frac r{X'(\theta)}\Bigr),\qquad
 G=\Psi^{-1}\circ F\circ\Psi .
\]
By Lemma~\ref{lem:km-coord}, $\Psi$ is a diffeomorphism of\/ $\R^2$ which commutes with the
translation by $(1,0)$ and satisfies $\Psi^*(dp_c\wedge dY)=dr\wedge d\theta$; it is of class
$C^{540}$, and $\frac34\le X'\le\frac54$. We write $G=(G_1,G_2)$.

\begin{lemma}[the step near the circle]\label{lem:ft-near}
There is a constant $C_A\ge1$, depending only on the constants of the data, such that:
\begin{enumerate}[label=\textup{(\alph*)},leftmargin=*]
\item $G$ is defined on\/ $\R\times[-\frac R2,\frac R2]$, and there
$G(\theta,r)=(\theta+\beta+s\,\mathcal A(\theta,r),\ r+\mathcal B(\theta,r))$ with
\[
 \|\mathcal A\|_{C^2}\le C_A,\qquad \|\mathcal B\|_{C^2}\le C_A(\eta_{\mathrm F}+\epsilon_F),
 \qquad |\partial_r^2\mathcal A-c_\beta|\le C_A(\eta_{\mathrm F}+\epsilon_F);
\]
\item $G(\theta,0)=(\theta+\beta,0)$ and
$DG(\theta,0)=\bigl(\begin{smallmatrix}1&sS(\theta)\\0&1\end{smallmatrix}\bigr)$;
\item at every point where $G$ is defined,
$\partial_rG_1(\theta,r)=(X^{-1})'(Y_1)\,\partial_{p_c}Y_1(Y,p_c)/X'(\theta)$, where
$(Y,p_c)=\Psi(\theta,r)$, $Y_1$ is the first component of $F(Y,p_c)$ and the derivative
$\partial_{p_c}$ is taken at fixed $Y$. In particular\/ $\partial_rG_1$ and\/
$\partial_{p_c}Y_1$ have the same sign.
\end{enumerate}
\end{lemma}

\begin{proof}
(a) For $|r|\le\frac R2$ the point $\Psi(\theta,r)$ satisfies
$|p_c|\le\eta_{\mathrm F}+\frac43\cdot\frac R2\le R$, so $F$ is defined there and has the form
of Theorem~\ref{thm:ft-circle}(a). Let $\hat u=u\circ X^{-1}$, so that $X^{-1}(y)=y-s\hat u(y)$;
since $|(X^{-1})'|\le\frac43$, $|\hat u|_3\le C|u|_3\le C\eta_{\mathrm F}$. Put
$\Lambda=X+\beta+s\,(z+A_\beta(\Psi,z))$. Then $G_1=X^{-1}(\Lambda)=\Lambda-s\hat u(\Lambda)$,
that is,
\[
 \mathcal A=u+z+A_\beta(\Psi,z)-\hat u(\Lambda).
\]
On $|r|\le\frac R2$ the derivatives of $\Psi$ of orders one and two are bounded by
$C(1+R)$, and $\|A_\beta\|_{C^2}\le C^\sharp+C_*(1+R)^2+1$ on\/ $\Omega$; this gives
$\|\mathcal A\|_{C^2}\le C$. Next, $\partial_r\Psi=(0,1/X')$, so
$\partial_r\Lambda=s\,\partial_pA_\beta(\Psi)/X'$ and $\partial_r^2\Lambda=s\,\partial_p^2A_\beta
(\Psi)/X'^2$, and
\[
 \partial_r^2\mathcal A=\frac{\partial_p^2A_\beta(\Psi)}{X'^2}
 -\hat u''(\Lambda)(\partial_r\Lambda)^2-\hat u'(\Lambda)\partial_r^2\Lambda .
\]
Here $\partial_p^2A_\beta=c_\beta+\partial_p^2\tilde e_{1,\beta}$, $|X'^{-2}-1|\le Cs\eta_{\mathrm
F}$, and the last two terms are bounded by $C\eta_{\mathrm F}$; this gives the bound for
$\partial_r^2\mathcal A-c_\beta$. For the second component,
$G_2=(p_{c,1}-v(G_1))\,X'(G_1)$ with $p_{c,1}=v+r/X'+\tilde e_{2,\beta}(\Psi,z)$, hence
\[
 \mathcal B=r\Bigl(\frac{X'(G_1)}{X'}-1\Bigr)+\bigl(v-v(G_1)+\tilde e_{2,\beta}(\Psi,z)
 \bigr)\,X'(G_1).
\]
Since $X'-1=su'$, $|u|_3+|v|_3\le\eta_{\mathrm F}$, $\|\tilde e_{2,\beta}\|_{C^2}\le\epsilon_F$
and $\|G_1-\theta\|_{C^2}\le C$, we get $\|\mathcal B\|_{C^2}\le C(\eta_{\mathrm
F}+\epsilon_F)$. The constants depend only on $C^\sharp$, $C_*$, $R$, $Z$.

(b) By Theorem~\ref{thm:ft-circle}(b)(i), $F\circ K=K(\cdot+\beta)$, and $\Psi(\theta,0)=K(\theta)$;
so $G(\theta,0)=(\theta+\beta,0)$. The derivative is computed in Lemma~\ref{lem:km-coord}
\textup{(}whose hypotheses are those of Theorem~\ref{thm:km-fold}(c)\textup{)}.

(c) $G_1(\theta,r)=X^{-1}\bigl(Y_1(X(\theta),v(\theta)+r/X'(\theta))\bigr)$; differentiate in
$r$. The factors $(X^{-1})'$ and $1/X'$ are positive.
\end{proof}

Let $\chi_0:\R\to[0,1]$ be a fixed smooth function with $\chi_0=1$ on $[-\frac12,\frac12]$
and support in $(-1,1)$. Let $b=\Delta^{-1}S$ \textup{(}Lemma~\ref{lem:km-cohom}(a); $S$ has
mean zero\textup{)}, so that $b(\theta+\beta)-b(\theta)=S(\theta)$, $b\in C^{536}$ and
$|b|_{536}\le\gamma_q^{-1}|S|_{540}\le\gamma_q^{-1}C_F\eta_{\mathrm F}$. Let $\psi$ be the time-one
map of the Hamiltonian
\[
 \mathsf K(\theta,r)=s\,\chi_0(r)\,b(\theta)\,\frac{r^2}2
\]
with respect to $dr\wedge d\theta$, that is, of the field
$V=(\partial_r\mathsf K,-\partial_\theta\mathsf K)$.

\begin{lemma}[the conjugation]\label{lem:ft-conj}
There is a constant $C_B$, depending only on $\gamma_q$, $C_F$ and $\chi_0$, such that:
\begin{enumerate}[label=\textup{(\alph*)},leftmargin=*]
\item $\psi$ is a diffeomorphism of\/ $\R^2$ of class $C^{535}$ which commutes with the
translation by $(1,0)$, preserves $dr\wedge d\theta$, and is exact:
$\psi^*(r\,d\theta)-r\,d\theta=d\mathsf L_\psi$ with a function $\mathsf L_\psi$ of period one in
$\theta$; it is isotopic to the identity through the maps of the flow;
\item $\psi=\id$ on\/ $\{|r|\ge1\}$, and $\psi(\{|r|<1\})=\{|r|<1\}$;
\item $\psi(\theta,0)=(\theta,0)$ and
$D\psi(\theta,0)=\bigl(\begin{smallmatrix}1&sb(\theta)\\0&1\end{smallmatrix}\bigr)$;
\item $\|\psi-\id\|_{C^3}+\|\psi^{-1}-\id\|_{C^3}\le C_B\,s\,\eta_{\mathrm F}$.
\end{enumerate}
\end{lemma}

\begin{proof}
We have $\|V\|_{C^3}\le\|\mathsf K\|_{C^4}\le C_\chi s|b|_4\le C_\chi\gamma_q^{-1}C_F\,s\,
\eta_{\mathrm F}$, with $C_\chi$ depending on $\chi_0$. Let $m\ge1$ be the smallest integer
with $C_\chi\gamma_q^{-1}C_F\le10m$; since $s\le1$ and $\eta_{\mathrm F}\le\frac1{10}$, we
have $\|V\|_{C^3}\le m$, without a condition on $s$. The time-one map $\psi$ of $V$ is the
time-$m$ map of the field $V/m$, whose norm in $C^3$ is at most one.
Lemma~\ref{lem:km-flow} applies with the variables $(\theta,r)$ in place of $(a,p)$,
$I=\R$, $\nu=0$, $M=1$, $T_0=m$, the order $3$ and $W=V/m$: by (a) of that lemma $\psi$ is
defined on $\R^2$ and $\|\psi-\id\|_{C^3}\le C_{\mathrm{fl}}\|V\|_{C^3}/m\le
C_{\mathrm{fl}}C_\chi\gamma_q^{-1}C_F\,s\eta_{\mathrm F}$, where $C_{\mathrm{fl}}$ depends
only on $m$, hence only on $\gamma_q$, $C_F$ and $\chi_0$; and by (b) it preserves the area
and is exact with a primitive of period one in $\theta$. The same holds for $\psi^{-1}$, the
time-one map of $-\mathsf K$. This gives
(d) and (a); the class of $\psi$ is that of $V$. Since $V=0$ on $\{|r|\ge1\}$, the points of
this set are fixed, and the complementary set, which is invariant under the bijection
$\psi$, is mapped onto itself; this is (b). On $\{r=0\}$ we have $\partial_r\mathsf K=0$ and
$\partial_\theta\mathsf K=0$, so the points of $\{r=0\}$ are fixed, and the derivative of the
flow along them satisfies $\frac d{d\tau}D\psi_\tau=DV(\theta,0)\,D\psi_\tau$ with the constant
matrix $DV(\theta,0)=\bigl(\begin{smallmatrix}0&sb(\theta)\\0&0\end{smallmatrix}\bigr)$, because
$\chi_0=1$ near $0$. Hence $D\psi(\theta,0)=\exp DV(\theta,0)$, which is (c).
\end{proof}

We now fix the accuracy of Theorem~\ref{thm:km-fold}. Let $C_2\ge C_A$ be the constant of
\eqref{eq:ft-C2} below; it depends only on the constants of the data. We put
\begin{equation}\label{eq:ft-eta}
 \kappa_*=\frac1{C_2}\min\Bigl\{\frac{c_*}4,\ \frac1{16}\Bigr\},\qquad
 \eta_{\mathrm F}=\min\Bigl\{\eta_1,\ \frac1{10},\ \kappa_*\Bigr\},
\end{equation}
and we assume, besides the hypotheses of Theorem~\ref{thm:ft-circle}(b) for this
$\eta_{\mathrm F}$, that $\epsilon_F\le\kappa_*$, where $\epsilon_F$ is the number
\eqref{eq:ft-epsF}. These are conditions $\delta\le\delta_1$ and $d\le d_1$ with numbers
$\delta_1,d_1>0$ which depend only on the design data, $\vartheta$, the final representative
and $h$, because $\epsilon_{\mathrm c}=C_R\delta^{1/(r+1)}$ increases with $\delta$. Since
$\delta=\eta+\bar d+e^{-\mu_Lh/d}$ and the sector is chosen before the amplitude, the first
condition is imposed as $\eta\le\frac12\delta_1$ on the sector and as
$\bar d+e^{-\mu_Lh/d}\le\frac12\delta_1$ on the amplitude
\textup{(}Remark~\ref{rem:fc-order}\,(4)\textup{)}.

Let $\tau_c=\tau_{c,E}$ and
\[
 \Phi_\sharp=\psi^{-1}\circ\Psi^{-1}\circ\tau_c\quad\text{on }\mathbb A_3,\qquad
 f_\sharp=\Phi_\sharp\circ f\circ\Phi_\sharp^{-1}=\psi^{-1}\circ G\circ\psi ,
\]
the second map on\/ $\Phi_\sharp(\mathbb A_4)$, with the lifts defined by the lifts of the
factors. We write $f_\sharp(\theta,r)=(\theta_1,r_1)$.

\begin{proposition}[the sign of the twist]\label{prop:ft-sign}
Under the assumptions made above the following holds.
\begin{enumerate}[label=\textup{(\alph*)},leftmargin=*]
\item $\Phi_\sharp$ is a diffeomorphism of class $C^{535}$ of\/ $\mathbb A_3$ onto an open
subset of\/ $\T\times\R$, whose lift commutes with the translation by $(1,0)$; it preserves
the area, $\Phi_\sharp^*(dr\wedge d\theta)=dp\wedge da$, and it is homotopic to the identity.
It maps the central circle\/ $\Gamma_0$ onto $\{r=0\}$, and it coincides with
$\Psi^{-1}\circ\tau_c$ on the set\/ $\Phi_\sharp^{-1}(\{|r|\ge1\})$.
\item On\/ $\T\times[-2,2]\subset\Phi_\sharp(\mathbb A_4)$: $f_\sharp(\theta,0)=(\theta+\beta,0)$,
$Df_\sharp(\theta,0)=\id$,
\[
 \bigl|\partial_r^2\theta_1-s\,c_\beta\bigr|\le\tfrac12\,s\,c_*,\qquad\text{hence}\qquad
 \sign\partial_r\theta_1=\sigma_c\sign r,\quad|\partial_r\theta_1|\ge\tfrac12\,s\,c_*|r|
 \quad(r\ne0).
\]
\item \emph{Strict twist of opposite signs on the two sides.} At every point of\/
$\Phi_\sharp(\overline{\mathbb A}_{\mathrm r})$, in particular of\/
$\Phi_\sharp(\fA_{\mathrm f})$, with $r\ne0$,
\[
 \sign\partial_r\theta_1=\sign c(E)\cdot\sign r .
\]
\end{enumerate}
\end{proposition}

\begin{proof}
(a) The map $\tau_c$ is a diffeomorphism of class $C^r$ of\/ $\mathbb A_3$ onto its image
with the stated properties by Remark~\ref{rem:ft-centre}(1), $\Psi^{-1}$ is a diffeomorphism
of class $C^{540}$ of\/ $\R^2$, and $\psi^{-1}$ one of class $C^{535}$; all three preserve
the area forms and commute with the translation by $(1,0)$. The map $\Psi$ is homotopic to
the identity through the maps with $tu$, $tv$ in place of $u$, $v$, and $\psi$ through its
flow. By Theorem~\ref{thm:ft-circle}(b), $\tau_c(\Gamma_0)=K(\R)=\Psi(\{r=0\})$, and
$\psi^{-1}$ fixes $\{r=0\}$ pointwise. The last assertion follows from
Lemma~\ref{lem:ft-conj}(b).

(b) Let $(\theta,r)\in\T\times[-2,2]$. Then $\psi(\theta,r)\in\T\times[-2,2]$, and
$\Psi(\psi(\theta,r))$ has $|p_c|\le3$; by \eqref{eq:ft-bands} this point is the image
under $\tau_c$ of a point of\/ $\mathbb A_4$, which by \eqref{eq:ft-pcj} and
\eqref{eq:ft-jdrift} has $|p|\le7$. Hence\/ $\T\times[-2,2]\subset\Phi_\sharp(\mathbb A_4)$. Thus $f_\sharp=
\psi^{-1}\circ G\circ\psi$ on $\T\times[-2,2]$, with $G$ as in Lemma~\ref{lem:ft-near}. By
Lemma~\ref{lem:ft-near}(b) and Lemma~\ref{lem:ft-conj}(c),
$f_\sharp(\theta,0)=(\theta+\beta,0)$ and
\begin{multline*}
 Df_\sharp(\theta,0)=\begin{pmatrix}1&-sb(\theta+\beta)\\0&1\end{pmatrix}
 \begin{pmatrix}1&sS(\theta)\\0&1\end{pmatrix}\begin{pmatrix}1&sb(\theta)\\0&1\end{pmatrix}\\
 =\begin{pmatrix}1&s\bigl(b(\theta)+S(\theta)-b(\theta+\beta)\bigr)\\0&1\end{pmatrix}=\id .
\end{multline*}
Let $Q=\psi^{-1}-\id$ and $P=\psi-\id$; by Lemma~\ref{lem:ft-conj}(d) their $C^3$ norms are
at most $C_Bs\eta_{\mathrm F}$. We have $\theta_1=G_1\circ\psi+Q_1\circ G\circ\psi$. By the
chain rule and Lemma~\ref{lem:ft-near}(a), the second derivative with respect to $r$ of
$Q_1\circ G\circ\psi$ is bounded by $C\|Q\|_{C^2}(1+\|G\circ\psi\|_{C^2})^2\le Cs\eta_{\mathrm F}$,
and
\[
 \partial_r^2(G_1\circ\psi)=\sum_{i,l}\partial_i\partial_lG_1(\psi)\,\partial_r\psi_i\,
 \partial_r\psi_l+\sum_i\partial_iG_1(\psi)\,\partial_r^2\psi_i
 =s\,\partial_r^2\mathcal A(\psi)+O(s\eta_{\mathrm F}),
\]
because $\partial_r\psi=(0,1)+\partial_rP$, $\partial_r^2\psi=\partial_r^2P$,
$\partial_i\partial_lG_1=s\,\partial_i\partial_l\mathcal A$, $\partial_\theta G_1=1+s\partial_\theta
\mathcal A$ and $\partial_rG_1=s\,\partial_r\mathcal A$. With Lemma~\ref{lem:ft-near}(a) we obtain
\begin{equation}\label{eq:ft-C2}
 \bigl|\partial_r^2\theta_1-s\,c_\beta\bigr|\le C_2\,s\,\bigl(\eta_{\mathrm F}+\epsilon_F\bigr)
 \qquad\text{on }\T\times[-2,2],
\end{equation}
with $C_2\ge C_A$ depending only on $C_A$ and $C_B$, hence only on the constants of the
data. By
\eqref{eq:ft-eta} and $\epsilon_F\le\kappa_*$ the right-hand side is at most
$\frac12sc_*$. Since $|c_\beta|\ge c_*$ and $\sign c_\beta=\sigma_c$, we get
$\sigma_c\partial_r^2\theta_1\ge\frac12sc_*$; as $\partial_r\theta_1(\theta,0)=0$,
integration in $r$ gives the rest of (b).

(c) Let $(\theta,r)=\Phi_\sharp(x)$ with $x\in\overline{\mathbb A}_{\mathrm r}$ and $r\ne0$.
If\/ $|r|\le\frac32$, (b) applies, since $\sign c(E)=\sigma_c$. Let\/ $|r|>\frac32$. We first
show that $f_\sharp=G$ on a neighbourhood of $(\theta,r)$. On the open set
$\{|r'|>\frac{11}8\}$ we have $\psi=\id$, so it suffices to show that the second component of
$G$ has absolute value greater than one at the points of this set near $(\theta,r)$, since
then $\psi^{-1}$ acts there as the identity. If\/ $\frac{11}8<|r'|\le\frac R2$, this follows
from $|\mathcal B|\le C_A(\eta_{\mathrm F}+\epsilon_F)\le2C_2\kappa_*\le\frac18$.
If\/ $|r'|>\frac R2$, the point $(Y,p_c)=\Psi(\theta',r')$ has
$|p_c|\ge\frac45\cdot\frac R2-\eta_{\mathrm F}\ge5$, so by \eqref{eq:ft-pcj} its graph
coordinate satisfies $|j|\ge\frac{10}3$; by \eqref{eq:ft-jdrift} the image has $|j_1|\ge3$,
hence $|p_{c,1}|\ge\frac32$, and the second component of $G$ is
$(p_{c,1}-v)X'$, of absolute value at least $\frac34(\frac32-\frac1{10})>1$.

Thus $\partial_r\theta_1=\partial_rG_1$ at $(\theta,r)$, and by Lemma~\ref{lem:ft-near}(c) its
sign is that of $\partial_{p_c}Y_1$ at $(Y,p_c)=\Psi(\theta,r)$. Here $p_c=v+r/X'$ has the
sign of $r$ and\/ $|p_c|\ge\frac45\cdot\frac32-\frac1{10}>1$. If\/ $|p_c|\le R$, by
Theorem~\ref{thm:ft-circle}(a)
\[
 \partial_{p_c}Y_1=s\,\bigl(c_\beta\,p_c+\partial_p\tilde e_{1,\beta}\bigr),\qquad
 |\partial_p\tilde e_{1,\beta}|\le\epsilon_F<c_*\le|c_\beta\,p_c| ,
\]
so $\sign\partial_{p_c}Y_1=\sigma_c\sign r$. If\/ $|p_c|>R$, then by \eqref{eq:ft-pcj} the
graph coordinate of the point satisfies $|j|\ge\frac23R\ge R_0$ and $\sign j=\sign r$, and
$|j|\le\frac{2H}d+1+\frac1{100}\le\frac{4H}d-4$ by \eqref{eq:ft-jdrift}, because
$x\in\overline{\mathbb A}_{\mathrm r}$ and $H/d\ge30$. By Proposition~\ref{prop:fc-centre}(b),
which applies since $E\in\cI_{2d}$, the derivative of $Y_1$ with respect to $p_c$ at fixed $Y$ has
the sign of $c(E)\,j$, that is, $\sign c(E)\cdot\sign r$.
\end{proof}

\begin{remark}\label{rem:ft-sign}
In the coordinates of Theorem~\ref{thm:km-fold}(c) the step is known only up to terms
$s\,r^2\Theta$ with a merely bounded $\Theta$, which do not determine the sign of the twist.
The proof above uses instead the central normal form \eqref{eq:fc-centre} on the whole set
$|p_c|\le R$, with its errors in $C^2$, and the closeness of the circle to $\{p_c=0\}$; the
second derivative of the angle with respect to $r$, divided by $s=d^2$, is then close to $c$
on $|r|\le2$. Between $|r|=\frac32$ and $|p_c|=R$ the sign comes from the normal form, and
beyond $|p_c|=R$ from Proposition~\ref{prop:fc-centre}(b), which is the reason for the choice
$R\ge2R_0$ in \eqref{eq:ft-R}.
\end{remark}

\subsection{Approximating circles}\label{ss:ft-approx}
In this subsection the system and the energy are fixed, and no uniformity is claimed: the
numbers below may depend on everything fixed so far. We first estimate the iterates of a map
close to an integrable twist map with a small twist, over a number of steps inversely
proportional to the twist.

\begin{lemma}[iterates over a bounded time]\label{lem:ft-iterate}
Let $k\ge1$, $M\ge1$ and $T_0>0$. There are $C_{\mathrm{it}}\ge1$ and $e_{\mathrm{it}}>0$,
depending only on $k$, $M$, $T_0$, with the following property. Let\/ $I$ be an interval,
$\tau\in(0,1]$, $\beta\in\R$, let $\varpi$ be a function of class $C^{k+1}$ on\/ $I$ with
$|\varpi^{(i)}|\le M\tau$ for $1\le i\le k+1$, and let
\[
 \mathsf f(x,w)=\bigl(x+\beta+\varpi(w)+A(x,w),\ w+B(x,w)\bigr),
\]
where $A,B$ are of class $C^k$ on $\R\times I$ and of period one in $x$, with
$e=\|(A,B)\|_{C^k(\R\times I)}\le e_{\mathrm{it}}\tau$. Let $1\le N\le T_0/\tau$ and let\/ $I'$
be the set of the points of\/ $I$ whose distance from $\R\setminus I$ is greater than $Ne$.
Then for $y\in\R\times I'$ and $0\le n\le N$ the iterates $\mathsf f^n(y)$ are defined and
lie in $\R\times I$, and
\[
 \mathsf f^n(x,w)=\bigl(x+n\beta+n\varpi(w)+A_n(x,w),\ w+B_n(x,w)\bigr),\qquad
 \|(A_n,B_n)\|_{C^k(\R\times I')}\le C_{\mathrm{it}}\,n\,e .
\]
\end{lemma}

\begin{proof}
Each application of $\mathsf f$ changes $w$ by at most $e$, so the iterates of points of
$\R\times I'$ stay in $\R\times I$ for $n\le N$. Let $\mathsf f_0^n(x,w)=(x+n\beta+n\varpi(w),
w)$ and $E_n=\mathsf f^n-\mathsf f_0^n=(A_n,B_n)$ on $\R\times I'$; thus $E_0=0$. Since
$\mathsf f^{n+1}=\mathsf f\circ\mathsf f^n$ and $\mathsf f_0(x',w')=(x'+\beta+\varpi(w'),w')$,
\[
 E_{n+1}=E_n+\bigl(\varpi(w+B_n)-\varpi(w),\ 0\bigr)+(A,B)\circ\mathsf f^n .
\]
We prove by induction that $\|E_n\|_{C^k}\le1$ for $n\le N$, where the norm is on $\R\times
I'$. Assume it for some $n<N$. The function $\varpi(w+B_n)-\varpi(w)=B_n\int_0^1\varpi'(w+\sigma
B_n)\,d\sigma$ has, by the formula of Fa\`a di Bruno and the rule for the derivatives of
products, $C^k$ norm at most $C\,M\tau\,\|B_n\|_{C^k}(1+\|B_n\|_{C^k})^k\le C'\tau\|E_n\|_{C^k}$.
The first derivatives of $\mathsf f_0^n$ are $1$, $n\varpi'(w)$ and zeros, and its higher
derivatives are $n\varpi^{(i)}(w)$; they are bounded by $1+nM\tau\le1+MT_0$. Hence the
derivatives of orders $1,\dots,k$ of $\mathsf f^n$ are bounded by $2+MT_0$, and by the formula
of Fa\`a di Bruno $\|(A,B)\circ\mathsf f^n\|_{C^k}\le C''\,e$. Thus
$\|E_{n+1}\|_{C^k}\le(1+C'\tau)\|E_n\|_{C^k}+C''e$, and
\[
 \|E_{n+1}\|_{C^k}\le C''\,e\sum_{i=0}^{n}(1+C'\tau)^i\le C''\exp(C'T_0)\,(n+1)\,e .
\]
Here $C'$, $C''$ depend only on $k$, $M$, $T_0$. Let $C_{\mathrm{it}}=C''\exp(C'T_0)$ and
$e_{\mathrm{it}}=1/(C_{\mathrm{it}}T_0)$. Then $C_{\mathrm{it}}(n+1)e\le C_{\mathrm{it}}T_0e/\tau
\le1$, which completes the induction and gives the bound.
\end{proof}

\begin{lemma}[the cubic normal form]\label{lem:ft-cubic}
Under the hypotheses of Proposition~\textup{\ref{prop:ft-sign}} there are a number $C_0$ with
\[
 \sign C_0=\sigma_c,\qquad|C_0|\ge\tfrac14\,s\,c_*,
\]
and a diffeomorphism $\psi_2$ of\/ $\R^2$ of class $C^{528}$ which commutes with the
translation by $(1,0)$, is exact and area preserving, equals the identity on $\{|r|\ge\frac12\}$,
maps $\{|r|<\frac12\}$ onto itself, and satisfies $\psi_2(\theta,0)=(\theta,0)$,
$D\psi_2(\theta,0)=\id$, such that $\mathsf H=\psi_2^{-1}\circ f_\sharp\circ\psi_2$ is defined on
$\R\times[-1,1]$ and
\[
 \mathsf H(\theta,r)=\bigl(\theta+\beta+C_0r^2+r^3\rho_1(\theta,r),\ r+r^4\rho_2(\theta,r)\bigr)
\]
with functions $\rho_1,\rho_2$ of class $C^{524}$ on\/ $\R\times[-1,1]$, of period one in
$\theta$.
\end{lemma}

\begin{proof}
On $\T\times[-2,2]$ the map $f_\sharp$ is of class $C^{535}$, the class of $\psi$ and of
$\Psi$ being $C^{535}$ and $C^{540}$, and that of $F$ at least $C^{k_{\mathrm F}}$. Let
$\mathsf c_2(\theta)=\frac12\partial_r^2\theta_1(\theta,0)$, a function of class $C^{533}$, and
$C_0=\langle \mathsf c_2\rangle$. By Proposition~\ref{prop:ft-sign}(b),
$|2\mathsf c_2-sc_\beta|\le\frac12sc_*$, which gives the sign and the bound of $C_0$. Let
$b_2=\Delta^{-1}(\mathsf c_2-C_0)$, of class $C^{529}$ by Lemma~\ref{lem:km-cohom}(a), so that
$b_2(\theta+\beta)-b_2(\theta)=\mathsf c_2(\theta)-C_0$, and let $\psi_2$ be the time-one map of the
Hamiltonian $\mathsf K_2=\chi_0(2r)\,b_2(\theta)\,r^3/3$. As in the proof of
Lemma~\ref{lem:ft-conj}, with an integer $m\ge\|V_2\|_{C^1}$ for the field $V_2$ below
\textup{(}no uniformity is needed here\textup{)}, $\psi_2$ is a diffeomorphism of class
$C^{528}$ with the stated
properties of commutation, exactness, area and support, and the points of $\{r=0\}$ are
fixed. The field $V_2=(\partial_r\mathsf K_2,-\partial_\theta\mathsf K_2)$ equals
$(b_2r^2,-b_2'r^3/3)$ near $\{r=0\}$, so $DV_2(\theta,0)=0$ and
$\partial_r^2V_2(\theta,0)=(2b_2(\theta),0)$. Differentiating the equation of the flow once and
twice with respect to $r$ along $\{r=0\}$, we get $D\psi_2(\theta,0)=\id$ and
$\partial_r^2\psi_2(\theta,0)=(2b_2(\theta),0)$; in the same way
$\partial_r^2\psi_2^{-1}(\theta,0)=(-2b_2(\theta),0)$.

Since $\psi_2$ maps $\R\times[-1,1]$ onto itself, $\mathsf H$ is defined there, and
$\mathsf H(\theta,0)=(\theta+\beta,0)$, $D\mathsf H(\theta,0)=\id$. For maps $P$, $P'$ with
$P(\theta,0)=(p(\theta),0)$ and $\partial_rP(\theta,0)=(0,1)$ the chain rule gives
$\partial_r^2(P'\circ P)(\theta,0)=\partial_r^2P'(p(\theta),0)+DP'(p(\theta),0)\,\partial_r^2P
(\theta,0)$. Applying it twice, with $Df_\sharp(\theta,0)=D\psi_2^{-1}(\theta,0)=\id$, we
obtain for the first component
\[
 \partial_r^2\mathsf H_1(\theta,0)=2b_2(\theta)+2\mathsf c_2(\theta)-2b_2(\theta+\beta)=2C_0 .
\]
By Taylor's formula with the integral remainder in $r$ at fixed $\theta$,
$\mathsf H_1=\theta+\beta+C_0r^2+r^3\rho_1$ and $\mathsf H_2=r+D_2(\theta)r^2+D_3(\theta)r^3+
r^4\rho_2$, where $D_i=\partial_r^i\mathsf H_2(\theta,0)/i!$ and $\rho_1$, $\rho_2$ are of class
$C^{524}$. The map $\mathsf H$ preserves the area, so $\det D\mathsf H\equiv1$. With
$\partial_\theta\mathsf H_1=1+O(r^3)$, $\partial_r\mathsf H_1=2C_0r+O(r^2)$,
$\partial_\theta\mathsf H_2=D_2'r^2+O(r^3)$ and $\partial_r\mathsf H_2=1+2D_2r+3D_3r^2+O(r^3)$,
uniformly in $\theta$,
\[
 \det D\mathsf H=1+2D_2\,r+3D_3\,r^2+O(r^3).
\]
Hence $D_2=D_3=0$. \textup{(}Before the conjugation the same computation gives $3D_3+\mathsf c_2'=0$;
the conjugation replaces $\mathsf c_2$ by its mean, and with it the cubic term of the momentum
disappears.\textup{)}
\end{proof}

\begin{proposition}[approximating circles]\label{prop:ft-approx}
Under the hypotheses of Proposition~\textup{\ref{prop:ft-sign}}, for each $\varepsilon=\pm1$
there is a sequence of invariant circles\/ $\Gamma^\varepsilon_n\subset\Int\fA_{\mathrm f}$ of
the step $f$, $n\ge1$, such that
\begin{enumerate}[label=\textup{(\alph*)},leftmargin=*]
\item $\Phi_\sharp(\Gamma^\varepsilon_n)=\{r=\gamma^\varepsilon_n(\theta)\}$ with functions
$\gamma^\varepsilon_n$ of class $C^1$ on\/ $\T$, $\varepsilon\gamma^\varepsilon_n>0$, and\/
$\|\gamma^\varepsilon_n\|_{C^1}\to0$ as $n\to\infty$;
\item $f$ on\/ $\Gamma^\varepsilon_n$ is conjugate, by an orientation preserving
homeomorphism, to the rotation by an irrational number.
\end{enumerate}
\end{proposition}

\begin{proof}
Let $C_0$, $\psi_2$, $\mathsf H$, $\rho_1$, $\rho_2$ be as in Lemma~\ref{lem:ft-cubic}, let
$\varsigma=\sign C_0$, $\varepsilon=\pm1$, and let $C_\rho\ge1$ be a bound of the $C^{k_1+1}$
norms of $\rho_1$, $\rho_2$ on $\R\times[-1,1]$, where $k_1=136$. For $t\in(0,\frac14]$ we
introduce the variable
\[
 w=\frac{\varepsilon\varsigma}t\,r,\qquad w\in I_\varsigma=\varsigma\,[\tfrac12,4],
\]
so that $|r|=t|w|\le1$. In the coordinates $(\theta,w)$ the map $\mathsf H$ is
\[
 \mathsf H_t(\theta,w)=\bigl(\theta+\beta+\varpi_0(w)+A(\theta,w),\ w+B(\theta,w)\bigr),\qquad
 \varpi_0(w)=C_0t^2w^2,
\]
with $A=\varepsilon\varsigma\,t^3w^3\rho_1(\theta,\varepsilon\varsigma tw)$ and
$B=\varepsilon\varsigma\,t^3w^4\rho_2(\theta,\varepsilon\varsigma tw)$; since every derivative with
respect to $w$ of $\rho_i(\theta,\varepsilon\varsigma tw)$ carries the factor $t$,
\[
 \|(A,B)\|_{C^{k_1}(\R\times I_\varsigma)}\le C_3\,t^3 ,
\]
with $C_3$ depending on $C_\rho$. The map $\mathsf H_t$ is area preserving and exact on
$\T\times I_\varsigma$: it is conjugate by a linear change of the momentum to $\mathsf H$, which
is exact because $f_\sharp$ is exact \textup{(}see the proof of
Theorem~\ref{thm:ft-ring} below, where it is shown that $\Phi_\sharp^*(r\,d\theta)-p\,da$
differs from a constant multiple of $da$ by an exact form\textup{)} and $\psi_2$ is exact, and
$\mathsf H_t^*(w\,d\theta)-w\,d\theta=\frac{\varepsilon\varsigma}t(\mathsf H^*(r\,d\theta)-
r\,d\theta)$. It is injective, being a conjugate of the injective map $f$.

\emph{The power.} Let $\tau=|C_0|t^2$, $N=\lceil1/\tau\rceil$, so that $1\le N\tau\le2$. On
$I_\varsigma$ we have $|\varpi_0'|\le8\tau$, $|\varpi_0''|=2\tau$, and the higher derivatives
vanish. Lemma~\ref{lem:ft-iterate} with $k=k_1$, $M=8$, $T_0=2$ applies if
$C_3t^3\le e_{\mathrm{it}}|C_0|t^2$, that is, for small $t$, and gives
\begin{gather*}
 \mathsf H_t^N(\theta,w)=\bigl(\theta+\varpi(w)+A_N,\ w+B_N\bigr),\qquad
 \varpi(w)=N\beta+N\varpi_0(w),\\
 \|(A_N,B_N)\|_{C^{k_1}(\R\times I')}\le\frac{2C_{\mathrm{it}}C_3}{|C_0|}\,t ,
\end{gather*}
where\/ $I'$ contains $\varsigma[\frac34,\frac72]$ for small $t$, because $Ne\le
2C_3t/|C_0|$. On\/ $\mathsf J=\varsigma[1,3]$ we have
$\varpi'(w)=2N|C_0|t^2|w|\in[2,12]$ and\/ $\|\varpi'\|_{C^{k_1}(\mathsf J)}\le16$. The map
$\mathsf H_t^N$ is exact and area preserving on $\T\times\mathsf J$, since
$(\mathsf H_t^N)^*(w\,d\theta)-w\,d\theta=\sum_{i<N}(\mathsf H_t^i)^*(\mathsf H_t^*(w\,d\theta)-
w\,d\theta)$.

\emph{The circles of the power.} Let $\epsilon_{\mathrm{fam}}$ be the number of
Theorem~\ref{thm:km-family} for $c_*=2$, $C_*=12$, $C_\varpi=16$, $\varrho=\frac14$,
$\gamma_0=\frac12$ and $\eta=\frac18$; it is an absolute number. For $t$ so small that
$2C_{\mathrm{it}}C_3t/|C_0|\le\epsilon_{\mathrm{fam}}$, the theorem applies to
$\mathsf H_t^N$ with the interval\/ $\mathsf J=[p_1-2\varrho,p_2+2\varrho]$,
$\{p_1,p_2\}=\varsigma\{\frac32,\frac52\}$. The set\/ $\mathsf D$ which it gives has measure at
least $\frac32-\frac12\cdot\frac32>0$, so it contains a point $p_\circ$, and
$\varsigma p_\circ\in[\frac54,\frac{11}4]$. The circle\/
$\Gamma=\{w=p_\circ+u_{p_\circ}(\theta)\}$, $\|u_{p_\circ}\|_{C^1}\le\frac18$, is invariant
under $\mathsf H_t^N$, and $\mathsf H_t^N$ on it is conjugate to the rotation by the irrational
number $\alpha=\varpi(p_\circ)$ by the orientation preserving homeomorphism
$h_\Gamma(X_{p_\circ}(\theta),p_\circ+u_{p_\circ}(X_{p_\circ}(\theta)))=\theta\bmod1$
\textup{(}the letter $h$ alone denotes the inner width\textup{)}.

\emph{One step.} We apply Lemma~\ref{lem:km-power} to $\mathsf H_t$ on the annulus
$\mathbb A=\T\times\varsigma[\frac34,\frac72]$. The curve\/ $\Gamma$ lies in
$\T\times\varsigma[\frac98,\frac{23}8]$, and by Lemma~\ref{lem:ft-iterate} its images under
$\mathsf H_t^i$, $i\le N$, lie within $Ne\le2C_3t/|C_0|\le\frac18$ of it, so in\/ $\mathbb A$.
Hypothesis (i) was just verified. For (ii) we use Lemma~\ref{lem:km-graph} with
$\omega(w)=\beta+\varpi_0(w)$ and the Lipschitz constant $\frac18$ of the graph: since
$|A_\theta|+(|\varpi_0'|+|A_w|)\frac18\le C_3t^3+(8|C_0|t^2+C_3t^3)\frac18\le\frac12$ for small
$t$, the image $\mathsf H_t(\Gamma)$ is a graph. By Lemma~\ref{lem:km-power},
$\mathsf H_t(\Gamma)=\Gamma$, and $\mathsf H_t$ on\/ $\Gamma$ is conjugate by $h_\Gamma$ to a rotation
$R_{\tau'}$ with $N\tau'\equiv\alpha\pmod1$; so $\tau'$ is irrational.

\emph{Back to the coordinates of Proposition~\ref{prop:ft-sign}.} In the coordinates
$(\theta,r)$ the circle\/ $\Gamma$ is the graph of $\hat\gamma(\theta)=\varepsilon\varsigma
t\,(p_\circ+u_{p_\circ}(\theta))$, with $\varepsilon\hat\gamma\in t[\frac98,\frac{23}8]$ and\/
$|\hat\gamma'|\le\frac t8$; it is invariant under $\mathsf H$, so $\psi_2(\Gamma)$ is invariant
under $f_\sharp$. Since $\psi_2(\theta,0)=(\theta,0)$, $D\psi_2(\theta,0)=\id$ and
$\partial_r^2\psi_{2,2}(\theta,0)=0$, we have $|D\psi_2(\theta,r)-\id|\le C|r|$ and
$|\psi_{2,2}(\theta,r)-r|\le C|r|^3$. The first component of
$\theta\mapsto\psi_2(\theta,\hat\gamma(\theta))$ has the derivative at least
$1-3Ct-3Ct\cdot\frac t8>0$, and it increases by one over a period; hence $\psi_2(\Gamma)$ is the
graph of a function $\gamma$ of class $C^1$, with $\varepsilon\gamma>0$, $|\gamma|\le4t$ and\/
$|\gamma'|\le Ct$ for small $t$. Let $t_n\to0$ be a sequence of admissible numbers $t$, and let
$\gamma^\varepsilon_n$ be the corresponding functions; then $\|\gamma^\varepsilon_n\|_{C^1}\to0$.
The set $\{r=0\}=\Phi_\sharp(\Gamma_0)$ is a compact subset (modulo the translations) of the
open set $\Phi_\sharp(\Int\fA_{\mathrm f})$, so for large $n$ the graph of
$\gamma^\varepsilon_n$ lies in it, and we discard the first terms. The circles
$\Gamma^\varepsilon_n=\Phi_\sharp^{-1}(\{r=\gamma^\varepsilon_n\})\subset\Int\fA_{\mathrm f}$
are invariant under $f$, and $f$ on them is conjugate, through $\Phi_\sharp$, $\psi_2$, the
change $r\mapsto w$ and $h_\Gamma$, to the irrational rotations $R_{\tau'}$; all these maps preserve
the orientation of the circles.
\end{proof}

\begin{remark}\label{rem:ft-orders}
The orders of smoothness suffice with a large margin. The map $F$ is of class $C^{k_{\mathrm F}}$, the
circle of class $C^{k_{\mathrm F}'}=C^{541}$ and $S$ of class $C^{540}$. The coordinates $\Psi$ cost one
derivative, the cohomological equation for $b$ four, the field of $\mathsf K$ one; so
$f_\sharp$ is of class $C^{535}$. The coefficient $\mathsf c_2$ costs two derivatives, the equation for
$b_2$ four and its field one, so $\mathsf H$ is of class $C^{528}$, and the remainders of
Taylor's formula are of class $C^{524}$, while Lemma~\ref{lem:ft-iterate} and
Theorem~\ref{thm:km-family} are applied in the order $k_1=136$. The central chart of
Theorem~\ref{thm:ft-ring} is of class $C^{535}$, more than the class $C^3$ required in
Section~\ref{ss:fx-charts}.
\end{remark}

\subsection{The tuned ring}\label{ss:ft-ring}

\begin{lemma}[graphs far from the centre]\label{lem:ft-graph}
Under the hypotheses of Proposition~\textup{\ref{prop:ft-sign}}, let $\gamma$ be a function of
class $C^1$ on\/ $\T$ with $|\gamma'|\le\frac18$, $4\le|\gamma|$ and
$\{p=\gamma(a)\}\subset\overline{\mathbb A}_{\mathrm r}$. Then $\Phi_\sharp(\{p=\gamma(a)\})$ is
the graph of a function $\hat\gamma$ of class $C^1$ on\/ $\T$, and\/ $|\hat\gamma|>1$,
$\sign\hat\gamma=\sign\gamma$.
\end{lemma}

\begin{proof}
At a point of the curve, by \eqref{eq:ft-jdrift} and \eqref{eq:ft-pcj}, $|j|\ge3.9$ and
$|p_c|\ge1.9$, with the signs of $\gamma$; so the coordinate $r=(p_c-v)X'$ of its image under
$\Psi^{-1}\circ\tau_c$ satisfies $|r|\ge\frac34\cdot1.8>1$ and has the same sign. By
Proposition~\ref{prop:ft-sign}(a), $\Phi_\sharp=\Psi^{-1}\circ\tau_c$ on the curve. The first
component of $\tau_c(a,p)$ is the first component $\Psi_{0,1}(a,p)$ of $\Psi_0$, so the first
component of $\Phi_\sharp(a,\gamma(a))$ is $\theta_\gamma(a)=X^{-1}(\Psi_{0,1}(a,\gamma(a)))$.
By \eqref{eq:ft-Psi0} and $(X^{-1})'\ge\frac45$,
\[
 \theta_\gamma'=(X^{-1})'\bigl(\partial_a\Psi_{0,1}+\partial_p\Psi_{0,1}\,\gamma'\bigr)
 \ge\tfrac45\bigl(1-\tfrac1{100}-\tfrac1{800}\bigr)>0,
\]
and $\theta_\gamma(a+1)=\theta_\gamma(a)+1$. So $\theta_\gamma$ is a diffeomorphism of
class $C^1$ of\/ $\R$, and the image is the graph of $\hat\gamma=r(\theta_\gamma^{-1}(\theta))$,
where $r(a)$ is the second component of $\Phi_\sharp(a,\gamma(a))$.
\end{proof}

\begin{theorem}[the tuned ring]\label{thm:ft-ring}
Let the hypotheses of Theorem~\textup{\ref{thm:ft-circle}(b)} hold with $\eta_{\mathrm F}$
given by \eqref{eq:ft-eta}, let $\epsilon_F\le\kappa_*$, let $\beta\in\mathsf B$ and
$E=E_\beta=g(\beta+d^2z(\beta))$, a point of\/ $\cI_d$. Then the fold chart\/ $\mathfrak F(E)$,
its step $f$ and its ring\/ $\fA_{\mathrm f}$ have the following properties, where $c=c(E)$;
in \textup{(4)} the statements on the ends are made for $E\in\cI$, the case in which the
circles of the ends are defined.
\begin{enumerate}[label=\textup{(\arabic*)},leftmargin=*]
\item \emph{The central circle.} $\Gamma_0\subset\Int\fA_{\mathrm f}$ is an essential
invariant circle on which $f$ is conjugate to the rotation by the Diophantine number $\beta$;
$\beta$ is the rotation number of the lift $f$ on\/ $\Gamma_0$.
\item \emph{The central chart.} There are a number $r_0$ and a diffeomorphism $\Phi_c$ of
class $C^3$ \textup{(}indeed $C^{535}$\textup{)} of an open annulus containing\/
$\fA_{\mathrm f}$ onto an open subset of\/ $\T\times\R$, with the coordinates $(\theta,r)$,
whose restriction to\/ $\Int\fA_{\mathrm f}$ is a chart of the ring in the sense of
Section~\textup{\ref{ss:fx-charts}}: its lift commutes with the translation by $(1,0)$ and
$\Phi_c^*(r\,d\theta)=p\,da+dG_{\Phi_c}$ with a function $G_{\Phi_c}$ of class $C^3$. In this
chart $\Gamma_0=\{r=r_0\}$, and the lift $(\theta_1,r_1)=f_c(\theta,r)$ of
$f_c=\Phi_cf\Phi_c^{-1}$ satisfies
\[
 \sign\partial_r\theta_1=\sign c\cdot\sign(r-r_0)\qquad(r\ne r_0)
\]
at all the points of\/ $\Phi_c(\Int\fA_{\mathrm f})$ and of its edges: the twist is strict and
of opposite signs on the two halves, and it vanishes exactly on the central circle.
\item \emph{Approximating circles.} On each side of\/ $\Gamma_0$ there is a sequence of
essential invariant circles which in the central chart are graphs of functions of class
$C^1$, on each of which $f$ is conjugate to an irrational rotation, and which converge to\/
$\Gamma_0$ uniformly, even in $C^1$.
\item \emph{The edges and the ends.} The edges $\Gamma^{\mathrm w}_\pm$ of the fold ring and
the edges of the two end rings are graphs of functions of class $C^1$ in the central chart.
The two end rings lie on different sides of\/ $\Gamma_0$; the end ring of the end
$\varepsilon$ lies in the half where $\varepsilon(r-r_0)>0$. If\/ $E\in\cI$, the circles of
the two ends \textup{(}Section~\ref{ss:fx-ends}\textup{)} are graphs of functions of class
$C^1$ in the central chart.
\end{enumerate}
The \emph{halves} of the ring, the two components of\/ $\fA_{\mathrm f}\setminus\Gamma_0$, are
the sets $\Phi_c^{-1}(\{\hat\gamma_-\le r<r_0\})$ and $\Phi_c^{-1}(\{r_0<r\le\hat\gamma_+\})$,
where $r=\hat\gamma_\pm(\theta)$ are the images of the edges $\Gamma^{\mathrm w}_\pm$ \textup{(}Figure~\ref{fig:central-chart}\textup{)}.
Moreover the numbers $z(\beta)$ satisfy \ref{fe-Z1} with the constant $C_z$ of
Theorem~\textup{\ref{thm:ft-circle}}, and \ref{fe-Z2} holds: for every
$\beta\in\mathsf B$ the energy $E_\beta$ lies in\/ $\cI_{2d}$, and \textup{(1)--(3)} hold for
it.
\end{theorem}

\input{figures/fig-central-chart}

\begin{proof}
\emph{The chart.} Let $\Phi_\sharp$ be the map of Proposition~\ref{prop:ft-sign}, defined on
the annulus\/ $\mathbb A_3\supset\overline{\mathbb A}_{\mathrm r}\supset\fA_{\mathrm f}$. The
$1$-form $\alpha=\Phi_\sharp^*(r\,d\theta)-p\,da$ is of class $C^{534}$ on $\mathbb A_3$, and
$d\alpha=\Phi_\sharp^*(dr\wedge d\theta)-dp\wedge da=0$. Let $\kappa$ be its integral over
the circle $\{p=0\}$, oriented by $a$. Since the lift of $\Phi_\sharp$ commutes with the
translation by $(1,0)$, the function $\theta\circ\Phi_\sharp-a$ is of period one in $a$, so
$\Phi_\sharp^*d\theta-da$ is exact and the integral of $\Phi_\sharp^*d\theta$ over that circle
is one. Put $r_0=-\kappa$ and $\Phi_c(x)=\Phi_\sharp(x)+(0,r_0)$. Then
\[
 \Phi_c^*(r\,d\theta)-p\,da=\alpha+r_0\,\Phi_\sharp^*d\theta
\]
is a closed form on the annulus\/ $\mathbb A_3$ whose integral over the generating circle is
$\kappa+r_0=0$, so it is the differential of a function $G_{\Phi_c}$ of class $C^{535}$ of
period one in $a$. The other properties of a chart of the ring are those of
Proposition~\ref{prop:ft-sign}(a). Since $\Phi_\sharp(\Gamma_0)=\{r=0\}$, we have
$\Gamma_0=\{r=r_0\}$ in the central chart, and $f_c$ is $f_\sharp$ conjugated by the
translation $(\theta,r)\mapsto(\theta,r+r_0)$, so $\partial_r\theta_1$ at the point
$(\theta,r)$ of the central chart is $\partial_r\theta_1$ of $f_\sharp$ at $(\theta,r-r_0)$.
Proposition~\ref{prop:ft-sign}(c) gives the sign in (2) at all the points of
$\Phi_c(\overline{\mathbb A}_{\mathrm r})$, which contains the image of the ring with its edges.

\emph{Exactness of $f_\sharp$.} Write $\Phi_\sharp^*(r\,d\theta)=p\,da+\kappa\,da+dG'$ with
$G'$ of period one in $a$, as above. On $\mathbb A_4$, by Lemma~\ref{lem:fc-step}(b),
\[
 \Phi_\sharp^*\bigl(f_\sharp^*(r\,d\theta)-r\,d\theta\bigr)=f^*(p\,da+\kappa\,da+dG')-(p\,da
 +\kappa\,da+dG')=d\bigl(\mathsf L_0+\kappa(a\circ f-a)+G'\circ f-G'\bigr),
\]
and $a\circ f-a$ is of period one in $a$, because the lift of $f$ commutes with the
translation by $(1,0)$. So $f_\sharp$, and $f_c$, are exact; this was used in the proof of
Proposition~\ref{prop:ft-approx}.

(1) By Theorem~\ref{thm:ft-circle}(b), $\Gamma_0$ is invariant and $f$ on it is conjugate to
the rotation by $\beta\in\cD_q$, which is the rotation number of the lift. By (ii) of that
theorem and \eqref{eq:ft-pcj}, \eqref{eq:ft-jdrift}, the points of\/ $\Gamma_0$ satisfy
$|p_c|\le\eta_{\mathrm F}$, $|j|\le2\eta_{\mathrm F}$, $|p|\le1$, while by
Proposition~\ref{prop:fc-ends}(d) the edges of the fold ring are graphs $p=p_\circ+u(a)$ with
$|p_\circ\mp\frac{2H}d|\le\frac14$, $\|u\|_{C^1}\le\frac18$, and the ring is the closed annulus
between them. So $\Gamma_0\subset\Int\fA_{\mathrm f}$, and it is a graph in the chart $\Phi_c$;
it is an essential invariant circle in the sense of Section~\ref{ss:fx-suspension}.

(3) This is Proposition~\ref{prop:ft-approx}: the circles $\Gamma^\varepsilon_n$ lie in
$\Int\fA_{\mathrm f}$, are invariant, and in the central chart are the graphs of
$r_0+\gamma^\varepsilon_n$, which lie on the side $\varepsilon(r-r_0)>0$ and converge to
$r_0$ in $C^1$.

(4) The edges $\Gamma^{\mathrm w}_\pm$ are graphs $p=p_\circ+u(a)$ as in (1). If\/ $E\in\cI$,
then by \eqref{eq:fx-epsflat} and Section~\ref{ss:fx-ends} the circles of the end $\varepsilon$ are
graphs $p=\sigma_\varepsilon(t+u_t(a))$ with $|t-\tilde p^\varepsilon|\le\frac12$, where
$\sigma_\varepsilon\tilde p^\varepsilon=\varepsilon H/d$, and\/
$\|u_t\|_{C^1}\le\epsilon_\flat\le\frac18$. By Proposition~\ref{prop:fc-ends}(b) and
Theorem~\ref{thm:ring-kam}(b), the edges of the end ring of the end $\varepsilon$ are graphs
$p=\sigma_\varepsilon(p_\circ+u(a))$ with $|p_\circ-\tilde p^\varepsilon|\le\frac{21}4$ and\/
$\|u\|_{C^1}\le\frac18$, and the end ring is the closed annulus between them. All these curves
are graphs of functions $\gamma$ with $|\gamma'|\le\frac18$ and $\varepsilon\gamma\ge\frac Hd-6
\ge24$ for the curves of the end $\varepsilon$, respectively $|\gamma\mp\frac{2H}d|\le\frac38$
for $\Gamma^{\mathrm w}_\pm$; they lie in\/ $\overline{\mathbb A}_{\mathrm r}$. By
Lemma~\ref{lem:ft-graph} their images under $\Phi_\sharp$, hence under $\Phi_c$, are graphs of
functions of class $C^1$, and the images of the edges of the end ring of the end
$\varepsilon$ lie in $\{\varepsilon(r-r_0)>0\}$. The image of this end ring is a compact
connected set which contains these two graphs and whose boundary lies on them, because\/
$\Phi_c$ is a homeomorphism onto its image; hence it is the closed region between the two
graphs, and it lies in $\{\varepsilon(r-r_0)>0\}$. The same argument is written out for the
fold ring in the next step. In particular $\hat\gamma_-<r_0<\hat\gamma_+$.

\emph{The halves.} Let $U=\Phi_c(\Int\fA_{\mathrm f})$ and
$U_0=\{\hat\gamma_-<r<\hat\gamma_+\}$. The set $U$ is open and connected, it contains
$\{r=r_0\}$, and it does not meet the graphs of $\hat\gamma_\pm$, which are the images of the
edges; so $U\subset U_0$. If $y_n=\Phi_c(x_n)\in U$ converge to $y\in U_0$, then, after a
translation by integers and the choice of a subsequence, $x_n\to x\in\fA_{\mathrm f}$ and
$y=\Phi_c(x)$; $x$ is not on an edge, since $y$ is not on the graphs of $\hat\gamma_\pm$.
Hence $U$ is closed in\/ $U_0$, and $U=U_0$. Therefore\/ $\Phi_c(\fA_{\mathrm f})
=\{\hat\gamma_-\le r\le\hat\gamma_+\}$, and the complement of $\{r=r_0\}$ in it consists of the
two connected sets named in the statement.

\emph{\ref{fe-Z1}, \ref{fe-Z2}.} The first is Theorem~\ref{thm:ft-circle}(b)(iv), with the
constant $C_z$ which depends only on the constants of the data; the second is
Theorem~\ref{thm:ft-circle}(b)(i) and what was just proved.
\end{proof}

\begin{remark}[the order of the choices]\label{rem:ft-order}
\begin{enumerate}[label=\textup{(\arabic*)},leftmargin=*]
\item The numbers $c_*$, $C_*$, $C_{a_0}$ and $Z$ depend on the design data and on
$\vartheta$; $q$ and\/ $\cI^\times$ on the routes; $C_\omega$, and with it $C^\sharp$, are
known after the final representative, through the interval\/ $\cI^+$. After the final
representative and the inner width $h$ the constant $C_t$ of
Proposition~\ref{prop:fc-centre}(b), hence $R_0$ and $R$, are known, then $C_R$, the
constants $\eta_1$, $C_F$ of Theorem~\ref{thm:km-fold}, the constants $C_A$, $C_B$, $C_2$, the
accuracy $\eta_{\mathrm F}$ and the number $C_z=\max\{Z,C_F,1\}$, and finally the thresholds
$s_0(\eta_{\mathrm F})$, $\epsilon_0(\eta_{\mathrm F})$ and the constant $C_1$. None of them
depends on the sector, on the perturbation $F$ in it, or on the amplitude.
\item In the last step the sector and the amplitude are chosen so that
$\delta=\eta+\bar d+e^{-\mu_Lh/d}$ and $d$ are so small that $C_\omega Zd\le1$,
\eqref{eq:ft-seg} holds,
$d^2\le s_0(\eta_{\mathrm F})$, $C_1(\epsilon_{\mathrm c}+d^2)\le\min\{\epsilon_0(\eta_{\mathrm
F}),\kappa_*\}$, $d\le h/(R+4)$, $30d\le H$, $\cI_{3d}\subset\cI^\times$, and so that the
conditions of Section~\ref{sec:fold-chart} hold. The sector is chosen first, with
$\eta\le\frac12\delta_1$; the amplitude then gives $\bar d+e^{-\mu_Lh/d}\le\frac12\delta_1$
and the conditions on $d$ \textup{(}Remark~\ref{rem:fc-order}\,(4)\textup{)}. The bound
\eqref{eq:ft-xiw} is not a separate condition: it follows from $\xi_{\mathrm w}\le\xi_{\mathrm
f}$, whose three parts are imposed in \ref{O9}, on the sector and on the amplitude. These are
conditions of the kind foreseen in \ref{O10} and \ref{O11}.
\item The approximating circles of Proposition~\ref{prop:ft-approx} are constructed for the
given system on the given level, without uniformity: the numbers $C_0$, $C_\rho$ and the
admissible values of $t$ depend on everything.
\item The circles of the ends are defined in Section~\ref{ss:fx-ends} for the energies of\/
$\cI$; this is why the statement on them in (4) is made for the tuned energies in\/ $\cI$.
The set\/ $M_F$ of Theorem~\ref{thm:fe-energy} lies in\/ $\cI$, so only these energies are
used in the passage of the folds.
\end{enumerate}
\end{remark}
}{}
\IfFileExists{sections/43-fold-energy.tex}{\section{The common energy}\label{sec:fold-energy}

The central circle of a fold exists only on special levels: for a fold with the fold
frequency $\omega(E)$ and for a Diophantine number $\beta$, the tuned energy is
$E=g(\beta+d^2z(\beta))$, $g=\omega^{-1}$, with the correction $z(\beta)$ of
Theorem~\ref{thm:ft-circle}. The two routes contain several folds, and the orbit which we
construct lies on one level; so one energy must be tuned for all the folds at once. In
this section we show that the energies with this property fill most of the interval\/
$\cI$. The argument uses only the bounds of the corrections: they are of size $d^2$, and
their Lipschitz constants with respect to the frequency, which are large, are still small
compared with $d^{-2}$.

\subsection{The setting}\label{ss:fe-setting}
Let the folds of the two routes $\mathfrak r^1$, $\mathfrak r^2$ be numbered by
$i=1,\dots,N_{\mathrm f}$; a fold is a fold point of an edge segment of one of the routes
together with a clock chart adapted to its plane, as in Section~\ref{ss:fc-setting}; one
such clock chart is fixed once for all for every fold point, so that every fold point is
counted once, and $N_{\mathrm f}\ge0$. For the fold $i$ let $\omega_i$ be the fold frequency, a real-analytic
function on a neighbourhood of $E_*$ with $\omega_i'\ne0$ \textup{(}see
\eqref{eq:fc-fold}\textup{)}. By Proposition~\ref{prop:reference}\,(d) there is an integer
$q$ such that $E_*$ is a point of density of the set
\[
 \bigl\{E:\ \omega_i(E)\in\cD_q\ \text{for }i=1,\dots,N_{\mathrm f}\bigr\} .
\]
We fix a compact interval\/ $\cI^\times$ which contains $E_*$ in its interior, such that
for every $i$ the function $\omega_i$ is defined on\/ $\cI^\times$, its derivative does not
vanish there, and the inverse function $g_i$ of\/ $\omega_i$ on\/ $\omega_i(\cI^\times)$ has
\[
 |g_i'|+|g_i''|\le C_g,\qquad|\omega_i'|\le C_g .
\]
The interval\/ $\cI^\times$, the integer $q$ and the number $C_g$ depend only on the routes,
that is, on the steps of the preparation which precede the choice of the strengths.

We use the following consequences of Theorems~\ref{thm:ft-circle} and~\ref{thm:ft-ring}.
There is a number $C_z\ge1$, which is known after the final representative and the inner
widths of the folds, and before the sector and the amplitude are chosen, such that for
every $F$ of the sector the following holds, if the sector, the interval\/
$\cI\subset\cI^\times$ and the amplitude are small enough. For every $i$ and every
\[
 \beta\in\mathsf B_i=\omega_i(\cI)\cap\cD_q
\]
there is a number $z_i(\beta)$, which may depend on $F$, such that
\begin{enumerate}[label=\textup{(Z\arabic*)},leftmargin=*]
\item\label{fe-Z1} $|z_i(\beta)|\le C_z$ and\/
$|z_i(\beta)-z_i(\beta')|\le C_z\,d^{-3/2}\,|\beta-\beta'|$ for $\beta,\beta'\in\mathsf B_i$;
\item\label{fe-Z2} the energy $E=g_i\bigl(\beta+d^2z_i(\beta)\bigr)$ is defined and lies in
the $2d$-neighbourhood of\/ $\cI$, and on the level $E$ the fold $i$ is \emph{tuned}: the
step of its fold chart\/ $\mathfrak F_i(E)$ has the central circle with the rotation number
$\beta$, the central chart and the approximating circles of Theorem~\ref{thm:ft-ring}.
\end{enumerate}
An energy $E$ is \emph{tuned for the fold $i$} if it is of the form \ref{fe-Z2} for some
$\beta\in\mathsf B_i$.

\subsection{The measure of the tuned energies}\label{ss:fe-measure}

\begin{lemma}\label{lem:fe-lip}
Let $K\subset\R$ be a compact set and\/ $\Phi:K\to\R$ a map with
\[
 |\Phi(e)-e|\le A,\qquad
 \bigl|(\Phi(e)-e)-(\Phi(e')-e')\bigr|\le B\,|e-e'|\qquad(e,e'\in K),
\]
where $B<1$. Then\/ $\Phi(K)$ is compact, $|\Phi(K)|\ge(1-B)\,|K|$, and for every interval
$I\supset K$
\[
 |I\setminus\Phi(K)|\le|I\setminus K|+B\,|I|+2A .
\]
\end{lemma}

\begin{proof}
The map\/ $\Phi$ is continuous, so\/ $\Phi(K)$ is compact, and
$|\Phi(e)-\Phi(e')|\ge(1-B)\,|e-e'|$; hence\/ $\Phi$ is injective and the inverse map of\/
$\Phi(K)$ onto $K$ is Lipschitz with the constant $(1-B)^{-1}$. A Lipschitz map of a subset
of the line increases the outer measure at most by the factor of its constant; this gives
$|K|\le(1-B)^{-1}|\Phi(K)|$. The set\/ $\Phi(K)$ lies in the $A$-neighbourhood of $I$, so
$|\Phi(K)\cap I|\ge(1-B)\,|K|-2A$, and
\[
 |I\setminus\Phi(K)|\le|I|-(1-B)\,|K|+2A\le|I\setminus K|+B\,|I|+2A .
\]
\end{proof}

\begin{theorem}[the common energy]\label{thm:fe-energy}
Let $N_{\mathrm f}\ge1$, and let the interval\/ $\cI\subset\cI^\times$ of the last step of
the preparation be a closed interval with the centre $E_*$, so short that
\begin{equation}\label{eq:fe-density}
 |\cI\setminus K_i|<\frac{|\cI|}{8N_{\mathrm f}},\qquad
 K_i=\{e\in\cI:\ \omega_i(e)\in\cD_q\},\qquad i=1,\dots,N_{\mathrm f},
\end{equation}
and let \ref{fe-Z1}, \ref{fe-Z2} hold. There is a constant $C$, depending only on $C_g$ and
$C_z$, such that if
\begin{equation}\label{eq:fe-small}
 C\sqrt d<1,\qquad N_{\mathrm f}\,\bigl(C\sqrt d\,|\cI|+2Cd^2\bigr)<\frac{|\cI|}8 ,
\end{equation}
then for every $F$ of the sector the set
\[
 M_F=\cI\cap\bigcap_{i=1}^{N_{\mathrm f}}\Phi_i(K_i),\qquad
 \Phi_i(e)=g_i\bigl(\omega_i(e)+d^2z_i(\omega_i(e))\bigr),
\]
is compact, $|M_F|>\frac34|\cI|$, and every $E\in M_F$ is tuned for every fold: for every
$i$ there is $\beta_i\in\mathsf B_i$ with $E=g_i(\beta_i+d^2z_i(\beta_i))$. If the routes
have no folds, we put $M_F=\cI$.
\end{theorem}

\begin{proof}
An interval with \eqref{eq:fe-density} exists, because $E_*$ is a point of density of each
of the sets $\{\omega_i\in\cD_q\}$; the sets $K_i$ are compact, since\/ $\cD_q$ is closed.
Let $h_i(e)=d^2z_i(\omega_i(e))$ for $e\in K_i$. By \ref{fe-Z1},
\[
 |h_i|\le C_zd^2,\qquad|h_i(e)-h_i(e')|\le C_zC_g\sqrt d\,|e-e'| .
\]
By \ref{fe-Z2} the points $\omega_i(e)+th_i(e)$, $0\le t\le1$, lie in the domain of $g_i$,
and
\[
 \Phi_i(e)-e=h_i(e)\int_0^1g_i'\bigl(\omega_i(e)+t\,h_i(e)\bigr)\,dt .
\]
Hence\/ $|\Phi_i(e)-e|\le C_gC_zd^2$, and the difference of the values of this function at
two points $e,e'\in K_i$ is at most
\[
 C_g\,|h_i(e)-h_i(e')|+C_zd^2\,C_g\bigl(C_g|e-e'|+|h_i(e)-h_i(e')|\bigr)
 \le C\sqrt d\,|e-e'| ,
\]
for all the pairs of points of $K_i$, whether or not they are separated by gaps of this
set. By Lemma~\ref{lem:fe-lip} with $A=Cd^2$ and $B=C\sqrt d$ and by \eqref{eq:fe-density},
\[
 |\cI\setminus\Phi_i(K_i)|<\frac{|\cI|}{8N_{\mathrm f}}+C\sqrt d\,|\cI|+2Cd^2 .
\]
Summing over $i$ and using \eqref{eq:fe-small} we get\/ $|\cI\setminus M_F|<\frac14|\cI|$.
The set $M_F$ is an intersection of compact sets. If $E\in M_F$, then $E=\Phi_i(e_i)$ with
$e_i\in K_i$, and $\beta_i=\omega_i(e_i)\in\mathsf B_i$.
\end{proof}

The numbers $e_i=\Phi_i^{-1}(E)$ are in general different for different folds, and
different from $E$: the label $\beta_i$ of the fold $i$ is not the fold frequency
$\omega_i(E)$ of the level, but differs from it by $d^2z_i(\beta_i)$. Everything else on
the level $E$, namely the charts, the stations, the passages and the anchors of both routes, is
defined by the equation $H+F=E$ with this one energy; no object is constructed on an
auxiliary level.

\begin{remark}[the weight]\label{rem:fe-weight}
The weight $w=d^{3/2}$ in \ref{fe-Z1} is one admissible choice in a range. In the
iteration of Section~\ref{sec:kam} the dependence of the map on the frequency enters
through the energy $E=g(\beta+d^2z)$, and a derivative with respect to $\beta$ of a function
of the rescaled energy $(E-E_0)/d$ costs a factor $d^{-1}$: the Lipschitz constants of the
errors are of order $\epsilon_{\mathrm c}/d+d^2$ \textup{(}proof of
Theorem~\ref{thm:ft-circle}(a)\textup{)}. Theorem~\ref{thm:km-fold} requires them to be at
most $\epsilon_F/w$ with $\epsilon_F=C_1(\epsilon_{\mathrm c}+d^2)$, and for $w=d^\nu$ this
holds for every $\nu\ge1$, since then $w\le d$ and $w\le1$. In
Theorem~\ref{thm:fe-energy} the Lipschitz constant of\/ $\Phi_i-\id$ is of order
$d^{2-\nu}$, which is small for $\nu<2$. We take $\nu=\frac32$; the value $\nu=1$ would
also be admissible.
\end{remark}

\subsection{The preparation}\label{ss:fe-C1}
We can now state the form of the condition \ref{C1} which Part~VII provides. Let the
objects of Theorem~\ref{thm:prep-three} for $n=3$, or of Theorem~\ref{thm:prep-higher} for
$n\ge4$, be chosen with the additional requirements of Section~\ref{sec:fold-setting}, and
let the interval\/ $\cI$ of the last step satisfy \eqref{eq:fe-density}.

\begin{corollary}\label{cor:fe-C1}
For every $F\in\Sect(O,\bar a)$ there is a compact set $M_F\subset\cI$ with\/
$|M_F|>\frac34|\cI|$ such that every $E\in M_F$ is tuned for every fold of the two routes,
and the level $\Lambda_{F,E}$ carries the two routes with the normal forms of Part~V at the
nodes and on the edges and the stations of Part~VI, and at every fold of the two routes:
the fold chart with its fold ring \textup{(}Propositions~\ref{prop:fc-chart}
and~\ref{prop:fc-ends}\textup{)}; the central circle, the central chart and the
approximating circles of Theorem~\ref{thm:ft-ring}; the stations near the fold
\textup{(}Lemma~\ref{lem:fo-near}\textup{)}; the end stations at the two cuts of the fold
strip, which have common anchors with the fold chart if\/ $\Reg$ satisfies the periodic
exclusions \textup{(}Proposition~\ref{prop:fc-ends}\,(c)\textup{)}; and the fold passages of
Proposition~\ref{prop:fx-passage}.
\end{corollary}

\begin{proof}
The set $M_F$ and the tuning are given by Theorem~\ref{thm:fe-energy}, whose hypotheses
\ref{fe-Z1}, \ref{fe-Z2} are provided by Theorems~\ref{thm:ft-circle} and~\ref{thm:ft-ring}.
For $E\in M_F\subset\cI$ the objects at a fold are those of
Propositions~\ref{prop:fc-chart}, \ref{prop:fc-ends} and~\ref{prop:fx-passage} and of
Lemma~\ref{lem:fo-near}, which hold for every energy of\/ $\cI$, and those of
Theorem~\ref{thm:ft-ring} for the tuned energy $E=g_i(\beta_i+d^2z_i(\beta_i))$; the normal
forms and the stations are those of Parts~V and~VI, which hold for every energy of\/
$\cI$. The hypotheses of all these statements are among the requirements of
Section~\ref{sec:fold-setting}.
\end{proof}
}{}
\IfFileExists{sections/44-fold-section.tex}{\section{The section of a fold}\label{sec:fold-section}

An orbit cannot cross the central circle of a fold ring inside the invariant surface of the
fold chart. It crosses it as it crosses an invariant graph on an ordinary edge: it leaves
the surface along the unstable side, passes through a section in the middle of a loop of
the strong system and returns along the stable side. In this section we describe the
section of a fold and the two sides, we embed the part of the section which contains all the
meetings into the cotangent bundle of a two-dimensional torus, and we show that an invariant
circle of the fold ring gives two Lagrangian tori there, its \emph{suspensions}, which become
exact after one common translation and have smooth exact approximations. We also fix the
objects at the two ends of the fold from which the passage starts and at which it arrives.
The variational argument of Section~\ref{sec:passage} is not available here, because the
labels have no twist at the central circle; it is replaced by the argument of
Sections~\ref{sec:barrier}--\ref{sec:fold-passage}.

\subsection{The setting}\label{ss:fx-setting}
Throughout the section a fold point of a route, an energy $E\in\cI$ and the fold chart\/
$\mathfrak F=\mathfrak F(E)$ of Proposition~\ref{prop:fc-chart} are fixed. The chart is
considered on the torus of the angles \textup{(}Lemma~\ref{lem:fc-torus}\textup{)}: we
write $(\mathbb V,\vartheta,d,\Xi)$ for the reduced chart of that lemma and $\mathcal K$
for its Hamiltonian, $\imath$ for the embedding, $\mathsf h$, $g$, $\mathfrak G$ for the
functions on $(\R/d\Z)\times\T\times\mathsf P_{\mathrm f}$, $\mathsf W^s$, $\mathsf W^u$ for
the fibres and $\mu_f$, $C_f$, $r_f$ for the constants; $(Y,j,x,P)$, $\zeta=(x,P)$, are the
local coordinates of the chart, in which
\[
 \mathcal K=\mathsf h(j)+N(\zeta;J,E)+G(s,Y,j,\zeta),\qquad J=J_f(E)+dj ,
\]
by \eqref{eq:fc-K}. The sign of a fold chart is $\sigma=1$. We denote by $f$ the step of the
chart and its lift, by\/ $\fA_{\mathrm f}$ the fold ring of
Proposition~\ref{prop:fc-ends}\,(d), by $\omega=dp\wedge da$ the
area form, and by\/ $\mathsf L_0(x)$, $x=(a,p)$, the integral of the form
$p\,da-\widehat{\mathcal H}\,ds$ along the solution of the restricted system from $(0,x)$
to $(d,f(x))$. The function\/ $\mathsf L_0$ is of class $C^1$ and of period one in $a$, and
by the formula for the first variation of the action
\begin{equation}\label{eq:fx-L0}
 d\,\mathsf L_0=f^*(p\,da)-p\,da .
\end{equation}
The ring\/ $\fA_{\mathrm f}$ and its interior are mapped onto themselves by $f$, the
solutions of the restricted system which start in the ring are defined for all times, and
their union, the suspension\/ $\fA_{\mathrm f}^\sharp$, is invariant under the restricted
flow and under the shift $T_d$ of the time by $d$. We use the conventions (i)--(iv) of
Section~\ref{ss:ps-setting}: the lifted time, the field $\mathcal X$ and the flow $\Phi^t$ of
the system of the chart on $\widehat{\mathcal V}$, the form
$\mathcal A=\vartheta-\mathcal K\,ds$, and the restricted flow $\varphi_{t_1,t_0}$. For
$n\in\Z$ we write
\[
 \mathsf L_0^{(n)}(x)=\sum_{0\le i<n}\mathsf L_0(f^ix)\quad(n\ge0),\qquad
 \mathsf L_0^{(n)}(x)=-\sum_{n\le i<0}\mathsf L_0(f^ix)\quad(n<0),
\]
for $x$ in the ring; then
$\mathsf L_0^{(n+1)}(x)-\mathsf L_0^{(n)}(x)=\mathsf L_0(f^nx)$ and, by \eqref{eq:fx-L0},
$d\,\mathsf L_0^{(n)}=(f^n)^*(p\,da)-p\,da$.

\emph{Smoothness in the time.} In Part~III the Hamiltonians of the charts are assumed to be
only continuous in the time, because the estimates there must not depend on $d$. In the
present section and in Sections~\ref{sec:barrier}--\ref{sec:fold-passage} the perturbation,
the energy and hence $d$ are fixed, and uniformity in $d$ is not needed. The Hamiltonian of
the fold chart is obtained from the analytic Hamiltonian $H+F$ by changes of variables of
class $C^k$ in all the variables, the time included: by Lemma~\ref{lem:fc-average}\,(b)
the map\/ $\Xi$ is of class $C^{r+6}$ on\/ $\widetilde{\mathcal V}$. The Hamiltonian of the
chart is not determined by\/ $\Xi$ alone, since the identity for the action form fixes only
its derivatives with respect to the space variables. In the proof of that lemma it is given
explicitly: it is $d^{-2}$ times the Hamiltonian\/ $\mathcal H$ of \eqref{eq:fc-avH}, minus a
constant, where\/ $\mathcal H$ is the Hamiltonian into which the removal of
Lemma~\ref{lem:fc-homological} transforms the reduced Hamiltonian of $H+F$ \textup{(}the
transformation is explicit in the extended phase space, see the proof of
Lemma~\ref{lem:homological}\textup{)}, written in the variables of the chart. So the
Hamiltonian of the chart is of class $C^{r+5}$ in all the variables, and
the objects of the fold chart are of class $C^3$ in all the variables, with bounds which
depend on $d$. For the
function\/ $\mathsf Z$ of Theorem~\ref{thm:hyp} this follows from
\eqref{eq:hyp-invariance}, which expresses $\partial_s\mathsf Z$ through\/ $\mathsf Z$,
its derivatives in $w$ and the field: by induction the derivatives $\partial_s^i\mathsf Z$
exist and are of class $C^{r+2-i}$ in $w$, and all the mixed derivatives are continuous. For the canonization it follows from its
construction in Step~4 of the proof of that theorem. For the fibres it follows from
Theorem~\ref{thm:fibres}: by (b) of that theorem the fibres at a fixed time $t_0$ are of
class $C^k$ in the base point and in the fibre coordinate; by (a) and (c) the flow maps
the fibre of a point at the time $t_0$ into the fibre, at the time $t$, of the point of
the same solution on the surface, so that\/
$\mathsf W^s(t,c;\xi')=\Phi^{t,t_0}\bigl(\mathsf W^s(t_0,c_0;\xi)\bigr)$, where $c_0$ is
the value at $t_0$ of the solution on the surface which passes through $c$ at the time
$t$, and $\xi'$ is the fibre coordinate of the right-hand side. By (a) of that theorem the
fibre coordinate of a point $u$ of the fibre, at the time $t$, of a point $V$ of the surface
is the component of $u-V$ in the fixed subspace\/ $\mathsf E_-$; so $\xi'$ is the
$\mathsf E_-$-component of $\Phi^{t,t_0}(\mathsf W^s(t_0,c_0;\xi))-V(t)$, where $V$ is the
solution on the surface which passes at the time $t$ through the point of the surface with
the coordinate $c$, and it is a function of $(t,c,\xi)$ of the class of the flow, of the
surface and of the fibres at the fixed time $t_0$. For $t=t_0$ we have $\xi'=\xi$; so for
$t$ close to $t_0$ the implicit function theorem gives $\xi$ as a function of $(t,c,\xi')$
of the same class. Hence the fibres are of class $C^3$ in all the variables. The changes of variables which lead from the
coordinates of Part~III to those of the fold chart are of class $C^3$ in all the
variables. We use this
without further mention: \emph{all the maps of this section are of class $C^3$ unless
stated otherwise}.

\subsection{The passage of a fold}\label{ss:fx-passage}
The following definition repeats Definition~\ref{def:ps-passage} without the conditions
which concern the twist.

\begin{definition}[fold passage]\label{def:fx-passage}
A \emph{fold passage} for the fold chart\/ $\mathfrak F$ and the ring\/ $\fA_{\mathrm f}$
consists of the following objects.
\begin{enumerate}[label=\textup{(\alph*)},leftmargin=*]
\item \emph{The section.} A hypersurface $\mathcal S\subset\widetilde{\mathcal V}$, a number
$r_0>0$ and coordinates $(Q,\lambda)$ on it as in
Definition~\ref{def:ps-passage}\,\textup{(a)}, of class $C^3$, with the angle $Y$ present,
$Q=(s,Y,z)\in\mathcal Q=(\R/d\Z)\times\T\times\bar B$, where $\bar B$ is the closed ball of
radius $r_0$ in $\R^{m-2}$, $\lambda=(\lambda_s,\lambda_Y,\lambda_z)\in\R^m$, such that
\begin{equation}\label{eq:fx-section}
 \mathcal A|_{\mathcal S}=\lambda\cdot dQ+dR_{\mathcal S}
\end{equation}
with a function $R_{\mathcal S}$ on $\mathcal S$.
\item \emph{The traces.} Numbers $H_{\mathrm p}\ge\tau_{\max}+2d$, $\tau_{\max}>0$, a compact set\/
$\widetilde{\mathcal V}_0\subset\widetilde{\mathcal V}$, an open interval\/ $\mathsf P_*$ with
compact closure in\/ $\mathsf P_{\mathrm f}$ which contains the $2$-neighbourhood of the
momenta of the points of\/ $\fA_{\mathrm f}$, and maps
$(A^n_\pm,\lambda^n_\pm):\mathcal D^n_\pm\to\R\times\R^m$ of class $C^3$, $n\in\Z$, on the
sets
\[
 \mathcal D^n_\pm=\bigl\{(Q,p)\in\tilde{\mathcal Q}\times\mathsf P_*:\
 nd-s\in[\pm H_{\mathrm p}-2d,\pm H_{\mathrm p}+2d]\bigr\},
\]
which satisfy the conditions \ref{ps-b1} and \ref{ps-b2} of
Definition~\ref{def:ps-passage} with\/ $\mathsf P_*$ in place of\/ $\mathsf P_{\mathsf C}$ and
$H_{\mathrm p}$ in place of the number $H$ of that definition. As
there, $\hat w^n_\pm(Q,p)$ is the point of the lifted section $\hat{\mathcal S}$ with the
coordinates $(Q,\lambda^n_\pm(Q,p))$, the point $(A^n_\pm(Q,p),p)$ is its \emph{label} read
at the index $n$, and\/ $\mathcal W^-$, $\mathcal W^+$ are the traces of the unstable and of
the stable side.
\item \emph{Regularity of the reading.} On the sets\/ $\mathcal D^n_\pm$
\[
 |\lambda^n_{\pm,Y}-p|+|\partial_p\lambda^n_{\pm,Y}-1|+|\partial_Y\lambda^n_{\pm,Y}|
 +|\partial_z\lambda^n_{\pm,Y}|
 \le\tfrac1{10},\qquad
 |\partial_YA^n_\pm-1|+|\partial_zA^n_\pm|\le\tfrac1{10},
\]
and\/ $|\partial_pA^n_\pm|\le C_A$ with a number $C_A\ge1$.
\item \emph{The transversal coordinates.} If $m\ge3$: on\/ $\mathcal D^n_\pm$ the matrices
$\partial_z\lambda^n_{-,z}-1$ and $\partial_z\lambda^n_{+,z}+1$ have norms at most
$\frac14$, $|\partial_Y\lambda^n_{\pm,z}|+|\partial_p\lambda^n_{\pm,z}|\le\frac1{10}$, and
for\/ $|z|=r_0$, all admissible indices $n_-,n_+$ and all $p_-,p_+\in\mathsf P_*$
\[
 z\cdot\bigl(\lambda^{n_-}_{-,z}(Q,p_-)-\lambda^{n_+}_{+,z}(Q,p_+)\bigr)>0 .
\]
\end{enumerate}
The points of\/ $\mathcal W^-$ are said to lie on the \emph{past side} and those of\/
$\mathcal W^+$ on the \emph{future side}; a point of\/ $\mathcal W^-\cap\mathcal W^+$ is a
\emph{meeting}.
\end{definition}

A point of the past side lies on a solution which comes from the invariant surface in the
past, and its label is the point of the surface which this solution follows in the past;
similarly for the future side.

The strong systems of the fold chart are the Hamiltonian systems of the functions
$N(\cdot\,;J,E)$ on the space of $\zeta=(x,P)$, with the saddle $\zeta=0$; they are periodic
in $x$ with the periods of\/ $\Z^l$. They differ from the strong systems
$(\mathsf K,V^{\mathrm d})$ of the design part, written in the variables $\zeta=(x,P)$ with
$x=\psi-\psi^{\mathrm d}_\circ(J,E)$, by terms which are small in $C^2$ with
$\xi_{\mathrm c}$ and $d$, and they have the same saddle and the same periods. For a family
of such systems which depends continuously on $(J,E)$, a \emph{family of loops} is a family
of solutions $\zeta_0(t;J,E)$ of these systems, continuous in all the variables, such that
$\zeta_0(t)\to0$ as $t\to-\infty$ and $\zeta_0(t)\to\zeta_+=(\mathsf m,0)$ as
$t\to+\infty$ with a fixed vector\/ $\mathsf m\in\Z^l$, and such that the unstable manifold
of the saddle $0$ and the stable manifold of the saddle $\zeta_+$ intersect along
$\zeta_0$ transversally in the level of the strong Hamiltonian. A \emph{family of loops of
the design part} is a family of loops $\zeta^{\mathrm d}_0(t;J,E)$ of the strong systems of
the design part, for $(J,E)$ in a compact neighbourhood of $(J_f(E_*),E_*)$ which is fixed
together with the family; for small $H$ and\/ $|\cI|$ this neighbourhood contains the
points $(J,E)$ with $E\in\cI$ and\/ $|J-J_f(E)|\le5H$. Such families exist. For $n=3$
the strong system of the design part is the pendulum with the potential
\eqref{eq:three-Vs}; its saddle has two separatrices, on which $x$ increases, respectively
decreases, by one, and for a system on the plane which is close to it in $C^2$ near the
separatrices the level curve through the saddle is again a regular curve outside the
saddles, close to that of the pendulum. This gives two families, with\/ $\mathsf m=\pm1$;
for one degree of freedom the transversality in the level holds trivially. For $n\ge4$ the
arc is covered by finitely many relatively open intervals whose closures carry loop
families of the design part \textup{(}Proposition~\ref{prop:higher-edges}\,(a)\textup{)};
the fold point is an interior point of one of them. A loop which is transverse in the
level persists, with the transversality and continuously, under perturbations of the
system which are small in $C^2$ and keep the saddle and the periodicity: this is the
implicit function theorem for the traces of the unstable manifold of the saddle and of the
stable manifold of its translate on a section of the level. Hence, if\/ $H$, $|\cI|$,
$\xi_{\mathrm c}$ and $d$ are small, a family of loops of the design part has a
\emph{continuation}: a family of loops $\zeta_0(t;J,E)$ of the systems $N(\cdot\,;J,E)$,
for $E\in\cI$ and\/ $|J-J_f(E)|\le5H$, with the same vector\/ $\mathsf m$, such that for
every $T>0$ the supremum of\/ $|\zeta_0(t;J,E)-\zeta^{\mathrm d}_0(t;J,E)|$ over\/ $|t|\le T$
tends to zero as $\xi_{\mathrm c}+d\to0$, uniformly in $(J,E)$.

\begin{proposition}[existence]\label{prop:fx-passage}
Let a family of loops of the design part be given. There are numbers $H_{\mathrm p}\ge1$,
$\tau_{\max}$, $r_0$, $C_A$, which depend only on the design data and on this family, such
that if the half-width $H$ of the fold strip, the length of\/ $\cI$, the errors
$\xi_{\mathrm c}$, $\xi_{\mathrm w}$ and $d$ are small enough, with thresholds of the same
kind, then for every $E\in\cI$ there is a fold passage for\/ $\mathfrak F(E)$ and the fold
ring with these numbers. Its section lies in the middle of the loops: it consists of points
whose component $\zeta$ lies near a point $\zeta^\times$ of a loop of the given family, on a
hypersurface through $\zeta^\times$ which depends only on the design data and on the
family, and the loops of the continuation cross this hypersurface near $\zeta^\times$. The
solutions of\/ \ref{ps-b1} and the tails of their bases are mapped by the chart into
$\Reg$.
\end{proposition}

\begin{proof}
\emph{The comparison system.} Let $K_0=\mathsf h(j)+N(\zeta;J_f+dj,E)$; this is
$\mathcal K$ without the error $G$. Its system is
\[
 \dot j=0,\qquad\dot\zeta=\mathbb J\,\partial_\zeta N(\zeta;J),\qquad
 \dot Y=\mathsf h'(j)+d\,\partial_JN(\zeta;J) ,
\]
so for every $j$ the variables $\zeta$ move as in the strong system of the point
$J=J_f+dj$. The set $\{\zeta=0\}$ is invariant, with the motion $\dot Y=\mathsf h'(j)$,
because $N$ vanishes at $\zeta=0$ to the second order. For a point $\zeta$ of the unstable
manifold $W^u(J)$ of the saddle $0$ of $N(\cdot\,;J)$, and for a point $\zeta$ of the
stable manifold $W^s(J)$ of the saddle $\zeta_+$, let
\[
 \upsilon^u(\zeta;J)=d\int_{-\infty}^0\partial_JN(\zeta(t);J)\,dt,\qquad
 \upsilon^s(\zeta;J)=d\int_0^{\infty}\partial_JN(\zeta(t);J)\,dt ,
\]
where $\zeta(t)$ is the solution of the strong system with $\zeta(0)=\zeta$; the integrals
converge, since $\partial_JN$ vanishes at the saddles to the second order and the
solutions approach them exponentially. Integrating the equation for $Y$ we see that the
solution of the comparison system through a point $(s,Y,j,\zeta)$ with $\zeta\in W^u(J)$
approaches in the past the solution of the invariant set through the point
$(s,Y-\upsilon^u(\zeta;J),j,0)$. A solution through a point with $\zeta\in W^s(J)$
approaches in the future the set $\{\zeta=\zeta_+\}$, which by
Lemma~\ref{lem:fc-torus}\,(a) is the invariant set $\{\zeta=0\}$ with the angle $Y$
decreased by $\partial_JI_*(J)\cdot\mathsf m$, and the solution of this set which it
approaches passes through the point with the angle
$Y+\theta_+(J)+\upsilon^s(\zeta;J)$, where
$\theta_+(J)=-\partial_JI_*(J,E)\cdot\mathsf m$. Thus for the comparison system the
graph is $\{\zeta=0\}$ with the coordinates $(a,p)=(Y,j)$, the strong unstable fibre of
the point $(s,a,p)$ consists of the points $(s,a+\upsilon^u(\zeta;J),p,\zeta)$ with
$\zeta$ in the local unstable manifold, and similarly for the stable fibres; the fibres
are characterized by the exponential approach.

\emph{The section.} Let $(J_\times,E_\times)=(J_f(E_*),E_*)$. Since the loop of the design
part of this point is not constant, after a linear change of the positions and a shift of
the time of the family we may assume that the velocity of the coordinate $x_1$ along this
loop does not vanish at the point $\zeta^\times=\zeta^{\mathrm d}_0(0;J_\times,E_\times)$;
these choices depend only on the design data and on the family. Let $\zeta_0(t;J,E)$ be the
continuation of the family. For small $H$, $|\cI|$, $\xi_{\mathrm c}$ and $d$ the loop
$\zeta_0(\cdot\,;J,E)$ is uniformly close to $\zeta^{\mathrm d}_0(\cdot\,;J_\times,E_\times)$
on a compact interval of the time around $0$, by the continuity of the family of the design
part and by the choice of the continuation; so it crosses the hypersurface
$\{x_1=x_1(\zeta^\times)\}$ transversally at a point close to $\zeta^\times$, at a time close
to $0$, and we shift its time so that this point is $\zeta_0(0;J,E)$. Let\/ $\mathcal S$ be
the image in\/ $\widetilde{\mathcal V}$ of the set of the points $(s,Y,j,\zeta)$ with
$x_1=x_1(\zeta^\times)$, with $\zeta$ in a small neighbourhood of $\zeta^\times$ and with\/
$|j|<4H/d-2$; the linear change of the positions is used only near the loop, where the
identifications of Lemma~\ref{lem:fc-torus}\,(a) play no role. We take\/
$\mathsf P_*=(-3H/d,3H/d)$: this interval contains the $2$-neighbourhood of the momenta of
the points of the fold ring, whose edges lie within $\frac12$ of\/ $\pm2H/d$, and the
points of the traces with the labels in\/ $\mathsf P_*$ have\/ $|j|<4H/d-2$. The set\/
$\mathcal S$ is an embedded hypersurface, transversal to the field for small $G$,
and $s$, $Y$, $x_\perp$, $j$, $P_\perp$, $\mathcal K$ are coordinates on it, where $\perp$
refers to the remaining $l-1$ strong pairs, because
$\partial\mathcal K/\partial P_1=\dot x_1\ne0$. As in the proof of
Proposition~\ref{prop:edges-passage}, the traces of the unstable manifold of the saddle $0$
and of the stable manifold of the saddle $\zeta_+$ of the strong system of the design part
of the point $(J_\times,E_\times)$ on the set $\{x_1=x_1(\zeta^\times)\}$ of its level
project to Lagrangian submanifolds of the space of $(x_\perp,P_\perp)$ which are
transverse at the image of $\zeta^\times$, and there are linear coordinates $(z,R)$ centred
at this image, with $dP_\perp\wedge dx_\perp=dR\wedge dz$, in which their tangent spaces are
$\{R=z\}$ and $\{R=-z\}$; they depend only on the design data and on the family. The
systems $N(\cdot\,;J,E)$ of the points of the strip differ from this strong system by
$O(H+|\cI|+\xi_{\mathrm c}+d)$ in $C^2$; hence the traces of their manifolds $W^u(J)$,
$W^s(J)$ are graphs
\[
 R=R^u(z;J,E),\qquad R=R^s(z;J,E),\qquad
 |R^u-z|+|R^s+z|\le C\bigl(|z|^2+H+|\cI|+\xi_{\mathrm c}+d\bigr),
\]
over the ball\/ $|z|\le r_0$, and the derivatives of $R^u-z$ and $R^s+z$ with respect to
$z$ are bounded by $C(r_0+H+|\cI|+\xi_{\mathrm c}+d)$, with a constant $C$ which depends
only on the design data and on the family. We put $Q=(s,Y,z)$ and
$\lambda=(-\mathcal K,j,R)$. By Lemma~\ref{lem:fc-torus}\,(a) the restriction of\/
$\vartheta-\mathcal K\,ds$ to\/ $\mathcal S$ is
$j\,dY+P_\perp\cdot dx_\perp-\mathcal K\,ds$ plus an exact form, that is,
$\lambda\cdot dQ$ plus an exact form. This is \textup{(a)} of
Definition~\ref{def:fx-passage}.

\emph{The traces of the comparison system.} For $G=0$ the trace of the unstable side is
the set of the points of\/ $\mathcal S$ with $R=R^u(z;J)$ and $N=0$, with arbitrary $s$,
$Y$, $j$. By the first step the label of such a point read at the index $n$ has the
momentum $p=j$ and the angle $Y-\upsilon^u+(nd-s)\,\mathsf h'(p)$, where $\upsilon^u$ is
taken at the point of the trace. Hence the trace is parametrized by $(Q,p)$ with
\[
 A^n_-=Y-\upsilon^u\bigl(\zeta^u(z;J);J\bigr)+(nd-s)\,\mathsf h'(p),\qquad
 \lambda^n_-=\bigl(-\mathsf h(p),\,p,\,R^u(z;J)\bigr),\qquad J=J_f+dp ,
\]
and similarly
$A^n_+=Y+\theta_+(J)+\upsilon^s(\zeta^s(z;J);J)+(nd-s)\,\mathsf h'(p)$,
$\lambda^n_+=(-\mathsf h(p),p,R^s(z;J))$. The points of the traces are reached from the
parts of the local fibres with the fibre coordinate less than $r_f/(2C_f)$, and reach
them, in a time which is bounded uniformly on the strip, and, since the loops of the
continuation are close to those of the design part, by a bound which depends only on the
design data and on the family; let $\tau_{\max}$ be such a bound and
$H_{\mathrm p}=\tau_{\max}+1$. The functions $\upsilon^{u}$, $\upsilon^s$, $\theta_+$ and
$R^u$, $R^s$ depend on $p$ through $J_f+dp$, so their derivatives with respect to $p$ are
$O(d)$, and $\upsilon^u$, $\upsilon^s$ are $O(d)$ with their derivatives in $z$. Therefore
for $G=0$
\[
 \lambda_{\pm,Y}=p,\qquad\partial_YA^n_\pm=1,\qquad|\partial_zA^n_\pm|\le Cd,\qquad
 |\partial_pA^n_\pm|\le(H_{\mathrm p}+2d)\,\mathsf t_++Cd ,
\]
the matrices $\partial_z\lambda_{-,z}-1$ and $\partial_z\lambda_{+,z}+1$ are bounded by
$C(r_0+H+|\cI|+\xi_{\mathrm c}+d)$, the derivatives of $\lambda_{\pm,z}$ with respect to $Y$
vanish and those with respect to $p$ are $O(d)$, and for\/ $|z|=r_0$
\[
 z\cdot\bigl(R^u(z;J_-)-R^s(z;J_+)\bigr)\ge2r_0^2
 -C\,r_0\bigl(r_0^2+H+|\cI|+\xi_{\mathrm c}+d\bigr) .
\]
We fix $r_0$ so small that $Cr_0\le\frac1{20}$, and then require that
$C(H+|\cI|+\xi_{\mathrm c}+d)\le\frac1{20}r_0$. Then \textup{(c)}, \textup{(d)} of the
definition hold for
the comparison system with half of the margins, with $C_A=(H_{\mathrm p}+1)\,\mathsf t_++1$,
and \ref{ps-b1}, \ref{ps-b2} hold by the description of the fibres and by the periodicity.

\emph{The perturbation.} By Lemma~\ref{lem:fc-normal} the conclusions of
Proposition~\ref{prop:ring-normal} hold for the fold chart, with constants which do not
depend on $d$ and on the length of the strip: at every fixed time the fibres differ by at
most $C\xi_{\mathrm w}$ from those of the comparison system, in $C^1$ with respect to the
point of the graph and the coordinate of the fibre. The maps of the flow during a bounded
time, at fixed initial time, depend on $G$ continuously in $C^1$ with respect to the
point, uniformly on the strip, because\/ $|\mathsf h''|\le\mathsf t_+$, and the labels are
obtained from the bases by the flow of the restricted system during a time at most
$H_{\mathrm p}+1$, which differs from the flow of\/ $\mathsf h$ by $O(\xi_{\mathrm w})$ in
the same sense. Hence, as in the proof of Proposition~\ref{prop:edges-passage}, the
transported sides meet\/ $\mathcal S$ along manifolds which are parametrized by $(Q,p)$,
where $p$ is the momentum of the label read at $n$, by maps $(A^n_\pm,\lambda^n_\pm)$ whose
components $A^n_\pm$, $\lambda^n_{\pm,Y}$ and $\lambda^n_{\pm,z}$, together with their first
derivatives with respect to $(Y,z,p)$, differ from those of the comparison system by
$O(\xi_{\mathrm w})$. No such estimate is claimed for the component
$\lambda^n_{\pm,s}=-\mathcal K$, which contains the term $-\mathsf h(\lambda^n_{\pm,Y})$:
since $\mathsf h'$ is of order $1/d$, the deviation $\lambda^n_{\pm,Y}-p=O(\xi_{\mathrm w})$
changes it by $O(\xi_{\mathrm w}/d)$, which is not small; this component does not occur in
\textup{(c)}, \textup{(d)}. Nor is an estimate claimed for the derivatives with respect to
the time $s$, which are not small: the error $G$ is transported with the velocity
$\mathsf h'$ of the angle, of order $1/d$. For small $\xi_{\mathrm w}$ and $d$ this gives
\textup{(b)}--\textup{(d)}: the conditions \textup{(b)} contain no estimates, and in
\textup{(c)}, \textup{(d)} only the components $A^n_\pm$, $\lambda^n_{\pm,Y}$,
$\lambda^n_{\pm,z}$ and their derivatives with respect to $(Y,z,p)$ occur. The maps are of
class $C^3$ by the remark on the smoothness in the time. The solutions of \ref{ps-b1} stay
near the loops, over the strip, and the chart maps its domain into $\Reg$.
\end{proof}

The thresholds of the proposition depend only on the design data and on the family of the
loops of the design part, through the radius $r_0$ and the constants of the proof. The
conditions on $H$ are of the kind of \eqref{eq:fc-H} and are imposed in \ref{O8}; those on
the errors and on $d$ are imposed in \ref{O9} and \ref{O11}; those on the length of\/
$\cI$ are conditions of the last step, imposed in \ref{O11} together with the other
conditions on\/ $\cI$. In particular the condition
$C(H+|\cI|+\xi_{\mathrm c}+d)\le\frac1{20}r_0$ of the proof is imposed in four parts,
$CH$, $C\xi_{\mathrm c}$, $C|\cI|$, $Cd\le\frac1{80}r_0$, at these four stages. If the
radius $r_0$ is decreased, as Lemma~\ref{lem:vi-sections} requires, these thresholds
decrease with it; the decreased radius depends
only on the loops of the design part, on $\tau_{\max}$ and on the number $\rho_1$ of the
fold chart, which are known before $H$ is chosen, so the conditions remain of the same
kind. The section is placed relative to a loop of the design part: the point
$\zeta^\times$ and the hypersurface $\{x_1=x_1(\zeta^\times)\}$ are known after the design
part, before $\xi_{\mathrm c}$ and $d$ are chosen. The number $C_A$ is known before the
errors are chosen.

From now on a fold passage is fixed. Lemma~\ref{lem:ps-bases} holds for it with the same
proof, which uses only \ref{T1r}, \ref{T2r}, \ref{T4r},
Proposition~\ref{prop:ring-sides}, whose proof does not involve the twist, the conditions
\ref{ps-b1}, \ref{ps-b2}, the inequality $H_{\mathrm p}\ge\tau_{\max}+2d$ and the invariance
of the ring: for a point $w$ of the lifted trace
$\hat{\mathcal W}^\pm$ whose label lies in the ring, the label read at the index $0$ is
denoted by $\pi_\pm(w)\in\fA_{\mathrm f}$; the labels read at the index $n$ are
$f^n(\pi_\pm(w))$,
\begin{equation}\label{eq:fx-shift}
 \pi_\pm\circ T_d=f^{-1}\circ\pi_\pm,
\end{equation}
the maps $\pi_\pm$ are of class $C^3$ on the open sets $\hat{\mathcal W}^\pm_\circ$ of the
points with labels in $\Int\fA_{\mathrm f}$ \textup{(}in the parameters $(Q,p)$ of an
admissible index $n$ the map $\pi_\pm$ is $f^{-n}(A^n_\pm(Q,p),p)$, the maps $A^n_\pm$ and
$\hat w^n_\pm$ are of class $C^3$, and $\hat w^n_\pm$ is an immersion by
Definition~\ref{def:fx-passage}\,(c)\textup{)}, and on these sets
\begin{equation}\label{eq:fx-area}
 \pi_\pm^*\omega=d\mathcal A|_{\hat{\mathcal W}^\pm} .
\end{equation}
The solution through a point of\/ $\hat{\mathcal W}^-_\circ$ is defined for all negative
times, stays in a compact subset of\/ $\widetilde{\mathcal V}$ and approaches the image of
the solution of its label; similarly for\/ $\hat{\mathcal W}^+_\circ$ and the positive
times. We use lifted angles for the labels: by \ref{ps-b2} the lifted label
$\tilde\pi_\pm(w)\in\R\times\mathsf P_{\mathrm f}$ is defined for a point with a lifted
coordinate $Y\in\R$, it increases by $(1,0)$ when $Y$ increases by one, and
$\tilde\pi_\pm(T_dw)=f^{-1}(\tilde\pi_\pm(w))$ for the lift of $f$.

\subsection{The sides and the reduced section}\label{ss:fx-sides}

\begin{lemma}[the sides]\label{lem:fx-sides}
Let\/ $\mathsf J$ be the interval of the points of\/ $\mathsf P_*$ at a distance greater
than $\frac15$ from its ends.
\begin{enumerate}[label=\textup{(\alph*)},leftmargin=*]
\item There are functions $v_\pm$, $e_\pm$ of class $C^3$ on $\mathcal Q\times\mathsf J$,
with values in $\R^{m-2}$ and in $\R$, such that the part of\/ $\mathcal W^\pm$ with
$\lambda_Y\in\mathsf J$ is the graph
\[
 \lambda_z=v_\pm(Q,j),\qquad\lambda_s=e_\pm(Q,j),\qquad j=\lambda_Y\in\mathsf J .
\]
The matrices $\partial_zv_--1$ and $\partial_zv_++1$ have norms at most $\frac13$, and
$|\partial_Yv_\pm|+|\partial_jv_\pm|\le\frac14$.
\item If $m\ge3$, for every $(s,Y,j)$ the equation $v_-(s,Y,z,j)=v_+(s,Y,z,j)$ has exactly
one solution $z=Z_*(s,Y,j)$ in $\bar B$; it satisfies\/ $|Z_*|<r_0$, and $Z_*$ is of class
$C^3$ with\/ $|\partial_YZ_*|+|\partial_jZ_*|\le\frac38$.
\item For an admissible index $n$ let\/ $\mathsf a^n_\pm$, $\mathsf p^n_\pm$ be the angle
and the momentum of the label, read at $n$, of the point of\/ $\hat{\mathcal W}^\pm$ with
the coordinates $(s,Y,z,j)$. For fixed $s$, $z$, $n$ the map
$(Y,j)\mapsto(\mathsf a^n_\pm,\mathsf p^n_\pm)$ is a
diffeomorphism of\/ $\R\times\mathsf J$ onto an open subset of\/
$\R\times\mathsf P_*$ which commutes with the translations by $(1,0)$ and whose image
contains the points whose momenta lie in the $1$-neighbourhood of the momenta of\/
$\fA_{\mathrm f}$. The same holds for the maps
$(Y,j)\mapsto(\mathsf a^n_\pm,\mathsf p^n_\pm)(s,Y,Z_*(s,Y,j),j)$.
\end{enumerate}
\end{lemma}

\begin{proof}
(a) Fix $Q$ and an admissible $n$. By \textup{(c)} of Definition~\ref{def:fx-passage} the
function $p\mapsto\lambda^n_{\pm,Y}(Q,p)$ is increasing with a derivative in
$[\frac9{10},\frac{11}{10}]$ and differs from $p$ by at most $\frac1{10}$; so it has an
inverse $p=\mathsf p^n_\pm(Q,j)$ defined for $j\in\mathsf J$, of class $C^3$ by the implicit
function theorem, with\/ $|\partial_Y\mathsf p^n_\pm|+|\partial_z\mathsf p^n_\pm|\le
\frac19$. We put
$v_\pm(Q,j)=\lambda^n_{\pm,z}(Q,\mathsf p^n_\pm(Q,j))$ and
$e_\pm(Q,j)=\lambda^n_{\pm,s}(Q,\mathsf p^n_\pm(Q,j))$. By \ref{ps-b2} these functions do not
depend on the admissible $n$ and are invariant under $T_d$ and under the translation of
$Y$ by one \textup{(}the momentum $p'$ of \ref{ps-b2} differs from $p$ by less than
$\frac1{10}$, hence lies in\/ $\mathsf P_*$\textup{)}; hence they are functions on $\mathcal Q\times\mathsf J$. The bounds follow from
\textup{(d)} by the chain rule:
$\partial_zv_\pm=\partial_z\lambda_{\pm,z}+\partial_p\lambda_{\pm,z}\,\partial_z\mathsf p$,
and the last term has the norm at most $\frac1{10}\cdot\frac19$.

(b) Let $V(z)=v_-(s,Y,z,j)-v_+(s,Y,z,j)$. By (a) the matrix $\partial_zV-2$ has the norm at
most $\frac23$, so $(V(z)-V(z'))\cdot(z-z')\ge\frac43|z-z'|^2$ and $V$ is injective on the
ball. By \textup{(d)}, $z\cdot V(z)>0$ on the sphere\/ $|z|=r_0$; hence the field $V$ is
homotopic on the sphere to the outward normal among nonvanishing fields, its degree is one,
and it has a zero in the open ball. The zero is unique, and it is a $C^3$ function of
$(s,Y,j)$ by the implicit function theorem, with
$\partial Z_*=-(\partial_zV)^{-1}\partial V$, where\/ $\|(\partial_zV)^{-1}\|\le\frac34$ and
$|\partial_YV|+|\partial_jV|\le\frac12$ by (a).

(c) We have $\mathsf p^n_\pm$ as in (a) and
$\mathsf a^n_\pm(s,Y,z,j)=A^n_\pm(Q,\mathsf p^n_\pm(Q,j))$. For fixed $s$, $z$, $Y$ the map
$j\mapsto\mathsf p^n_\pm$ is an increasing diffeomorphism of\/ $\mathsf J$ onto an interval
which contains the points of\/ $\mathsf P_*$ at a distance greater than $\frac3{10}$ from its
ends. For fixed $s$, $z$ and a fixed value $p$ of\/ $\mathsf p^n_\pm$ the point $j$ is a
$C^1$ function of $Y$ with a derivative at most $\frac19$ in absolute value, and the angle
of the label is $A^n_\pm(Q,p)$, whose derivative with respect to $Y$ is at least
$\frac9{10}$ and which increases by one with $Y$. Hence $Y\mapsto\mathsf a^n_\pm$ is, on the
level set of\/ $\mathsf p^n_\pm$, an increasing diffeomorphism of\/ $\R$ which commutes with
the translation by one. Thus the map is a bijection onto its image; its Jacobian is
$\partial_YA^n_\pm\cdot\partial_j\mathsf p^n_\pm>0$, so the inverse is of class $C^3$, and
the image contains the set described. With $z=Z_*(s,Y,j)$ the same argument applies: the
level sets of the momentum of the label are again graphs $j=j_p(Y)$ with a small slope, on
which the angle of the label increases with a derivative at least
$\frac9{10}-\frac1{10}\cdot\frac38\cdot2$, since by \textup{(c)} of the definition and by
(b) the additional terms of the derivatives are at most $\frac1{10}\cdot\frac38$.
\end{proof}

\begin{definition}\label{def:fx-reduced}
The \emph{reduced section} is the submanifold
\[
 \mathcal S_*=\bigl\{z=Z_*(s,Y,j),\ \lambda_z=v_*(s,Y,j)\bigr\},\qquad
 v_*(s,Y,j)=v_\pm\bigl(s,Y,Z_*(s,Y,j),j\bigr),
\]
of the part of\/ $\mathcal S$ with $\lambda_Y\in\mathsf J$; for $m=2$ it is this part
itself. Its coordinates are $(s,Y,j,p_s)$, where $j=\lambda_Y$ and $p_s=\lambda_s$. The
\emph{sides} are the hypersurfaces
\[
 N_\pm=\mathcal W^\pm\cap\mathcal S_*=\bigl\{p_s=e^*_\pm(s,Y,j)\bigr\},\qquad
 e^*_\pm(s,Y,j)=e_\pm\bigl(s,Y,Z_*(s,Y,j),j\bigr),
\]
of\/ $\mathcal S_*$. We write $\hat{\mathcal S}_*$, $\hat N_\pm$ for their lifts in the
time and $N^\circ_\pm$, $\hat N^\circ_\pm$ for the parts with labels in
$\Int\fA_{\mathrm f}$.
\end{definition}

By Lemma~\ref{lem:fx-sides}\,(a), (b) a point of\/ $\mathcal S$ with $\lambda_Y\in\mathsf J$
is a meeting if and only if it lies in\/ $\mathcal S_*$ and $p_s=e^*_-=e^*_+$ at it:
\emph{all the meetings lie in the reduced section, and the meeting set is $N_-\cap N_+$}
\textup{(}Figure~\ref{fig:reduced-section}\textup{)}. By
Lemma~\ref{lem:fx-sides}\,(c), for every lifted time $s$ the reading of the label at the
index $0$ is a $C^1$ diffeomorphism of the slice of\/ $\hat N^\circ_\pm$ onto
$\Int\fA_{\mathrm f}$.

\input{figures/fig-reduced-section}

Let\/ $\T^2_d=\T\times(\R/d\Z)$ be the torus of the angles $(Y,s)$, and let $T^*\T^2_d$ be
its cotangent bundle with the coordinates $(Y,s,\mathcal J,\mathcal E)$ and the Liouville
form $\Lambda_0=\mathcal J\,dY+\mathcal E\,ds$.

\begin{proposition}[the embedding]\label{prop:fx-embedding}
Let $j_*\in\mathsf J$ and
\[
 U_*(s,Y,j)=\int_{j_*}^jv_*(s,Y,\varsigma)\cdot\partial_\varsigma Z_*(s,Y,\varsigma)\,
 d\varsigma ,
\]
and $U_*=0$ if $m=2$. The function $U_*$ is of class $C^2$, the functions
\[
 \mathcal J=j+v_*\cdot\partial_YZ_*-\partial_YU_*,\qquad
 \mathcal E=p_s+v_*\cdot\partial_sZ_*-\partial_sU_*
\]
are of class $C^1$, and $\partial_j\mathcal J\ge\frac56$. The map
\[
 \Theta:\mathcal S_*\to T^*\T^2_d,\qquad
 (s,Y,j,p_s)\mapsto\bigl(Y,s,\mathcal J(s,Y,j),\mathcal E(s,Y,j,p_s)\bigr)
\]
is a $C^1$ diffeomorphism onto an open set, which maps the fibres $\{s,Y,j=\mathrm{const}\}$
onto vertical lines along which only $\mathcal E$ changes, with
$\partial_{p_s}\mathcal E=1$, and
\begin{equation}\label{eq:fx-standard}
 \Theta^*\Lambda_0=\lambda\cdot dQ\,\big|_{\mathcal S_*}-dU_*
 =\mathcal A\,\big|_{\mathcal S_*}-d\bigl(U_*+R_{\mathcal S}\bigr).
\end{equation}
\end{proposition}

\begin{proof}
On\/ $\mathcal S_*$ we have $\lambda\cdot dQ=p_s\,ds+j\,dY+v_*\cdot dZ_*$, and
$v_*\cdot dZ_*-dU_*$ has no term with $dj$ by the definition of $U_*$; this gives the first
equality in \eqref{eq:fx-standard}, and the second is \eqref{eq:fx-section}. For fixed
$(s,Y)$ the function $j\mapsto\mathcal J$ is strictly increasing and, for fixed
$(s,Y,j)$, $p_s\mapsto\mathcal E$ is a translation; so $\Theta$ is injective, its Jacobian
is $\partial_j\mathcal J$, and it remains to bound this derivative from below. The
functions $v_*$ and $Z_*$ are of class $C^3$, so $U_*$ is of class $C^2$, the functions\/
$\mathcal J$, $\mathcal E$ are of class $C^1$, and
\[
 \partial_j\mathcal J=1+\partial_jv_*\cdot\partial_YZ_*-\partial_Yv_*\cdot\partial_jZ_* .
\]
Let $M=\partial_zv_-$ at the point $z=Z_*$, $\mathsf a=\partial_jZ_*$,
$\mathsf b=\partial_YZ_*$. Since $\partial v_*=\partial v_-+M\,\partial Z_*$ for the
derivatives with respect to $Y$ and $j$, the last two terms are equal to
\[
 \partial_jv_-\cdot\mathsf b-\partial_Yv_-\cdot\mathsf a
 +\mathsf a\cdot(M^t-M)\,\mathsf b .
\]
By Lemma~\ref{lem:fx-sides}, $|\partial_Yv_-|+|\partial_jv_-|\le\frac14$,
$|\mathsf a|+|\mathsf b|\le\frac38$ and\/ $\|M^t-M\|\le\frac23$; hence the sum is at most
$\frac14\cdot\frac38+\frac23\cdot\frac1{16}<\frac16$ in absolute value, and
$\partial_j\mathcal J\ge\frac56$.
\end{proof}

By means of\/ $\Theta$ we regard\/ $\mathcal S_*$ as an open subset of $T^*\T^2_d$, and the
sides $N_\pm$ as hypersurfaces in it. Their lifts to the covering of $T^*\T^2_d$ on which
$s\in\R$ are $\hat N_\pm$.

\subsection{The actions of the labels and the box coordinates}\label{ss:fx-action}

\begin{lemma}[actions]\label{lem:fx-action}
Lemma~\ref{lem:ps-action} holds for a fold passage: for an admissible index $n$ the
functions
\[
 S^n_\pm(Q,p)=I^n_\pm(Q,p)+\mathfrak G\bigl(nd,A^n_\pm(Q,p),p\bigr)
 -R_{\mathcal S}\bigl(\hat w^n_\pm(Q,p)\bigr)
\]
are defined on the set of the $(Q,p)\in\mathcal D^n_\pm$ with labels in
$\Int\fA_{\mathrm f}$, where $I^n_\pm$ are the limits defined before that lemma, and
\begin{enumerate}[label=\textup{(\roman*)},leftmargin=*]
\item $dS^n_\pm=\lambda^n_\pm\cdot dQ-p\,dA^n_\pm$;
\item in the situation of\/ \ref{ps-b2},
$S^{n+1}_\pm(Q,p')-S^n_\pm(Q,p)=-\mathsf L_0\bigl(A^n_\pm(Q,p),p\bigr)$;
\item $S^{n+1}_\pm(T_dQ,p)=S^n_\pm(Q,p)$ and $S^n_\pm(Q+e_Y,p)=S^n_\pm(Q,p)$.
\end{enumerate}
Consequently the function
\[
 B_\pm(w)=S^n_\pm(w)+\mathsf L_0^{(n)}\bigl(\pi_\pm(w)\bigr)-U_*(w),\qquad
 w\in\hat N^\circ_\pm ,
\]
where $S^n_\pm(w)$ is the value at the parameters of the point $w$, does not depend on the
admissible index $n$, is of class $C^1$, and
\begin{enumerate}[label=\textup{(\alph*)},leftmargin=*]
\item $dB_\pm=\Lambda_0\big|_{\hat N_\pm}-\pi_\pm^*(p\,da)$;
\item $B_\pm(T_dw)=B_\pm(w)+\mathsf L_0\bigl(\pi_\pm(T_dw)\bigr)$;
\item $B_\pm$ does not change when $Y$ increases by one.
\end{enumerate}
\end{lemma}

\begin{proof}
The proof of Lemma~\ref{lem:ps-action} uses \ref{T1r}, \ref{T4r}, the conditions
\ref{ps-b1}, \ref{ps-b2}, the invariance of the ring, and in (ii) the fact that the
integral of the form $p\,da-\widehat{\mathcal H}\,ds$ along the solution of the restricted
system during one step from the point $x$ is the action of this step; here this action
is\/ $\mathsf L_0(x)$, the sign is $\sigma=1$ and the constants $b_s$, $b_Y$ vanish. This
gives (i)--(iii).

Let $x=\pi_\pm(w)$, so that the label of $w$ read at $n$ is $x_n=f^n(x)$. By (ii),
\[
 S^{n+1}_\pm(w)+\mathsf L_0^{(n+1)}(x)=S^n_\pm(w)-\mathsf L_0(x_n)+\mathsf L_0^{(n)}(x)
 +\mathsf L_0(f^nx),
\]
so $B_\pm$ does not depend on $n$. By (i) and by the formula for
$d\,\mathsf L_0^{(n)}$,
\[
 d\bigl(S^n_\pm+\mathsf L_0^{(n)}\circ\pi_\pm\bigr)
 =\lambda\cdot dQ-x_n^*(p\,da)+x_n^*(p\,da)-\pi_\pm^*(p\,da)
\]
on the side, and $\lambda\cdot dQ-dU_*=\Lambda_0$ on\/ $\mathcal S_*$ by
\eqref{eq:fx-standard}; this is (a). For (b) we read $T_dw$ at the index $n+1$: its label
there is the label $x_n$ of $w$ at $n$, $S^{n+1}_\pm(T_dw)=S^n_\pm(w)$ by (iii),
$\pi_\pm(T_dw)=f^{-1}(x)$ by \eqref{eq:fx-shift}, and
$\mathsf L_0^{(n+1)}(y)=\mathsf L_0(y)+\mathsf L_0^{(n)}(fy)$ for $y=f^{-1}(x)$; the
function $U_*$ is invariant under $T_d$. Finally (c) follows from (iii) and from the
periodicity of\/ $\mathsf L_0$ and $U_*$.
\end{proof}

For a sign $\pm$, a lifted time $s$, a point $x\in\Int\fA_{\mathrm f}$ and a number $e$ let\/
$\mathsf b_\pm(s,x,e)$ be the point of\/ $\hat{\mathcal S}_*$ which has the coordinates
$(s,Y,j)$ of the point of\/ $\hat N^\circ_\pm$ at the time $s$ with the label
$\pi_\pm=x$, and
\[
 p_s=e^*_\pm(s,Y,j)+e .
\]
The number $e$ is the \emph{relative height} of the point over the side. We consider\/
$|e|<e_0$, with $e_0$ so small that these points belong to the domain of the section.

\begin{lemma}[box coordinates]\label{lem:fx-box}
The map\/ $\mathsf b_\pm$ is a diffeomorphism of class $C^1$ of\/
$\R\times\Int\fA_{\mathrm f}\times(-e_0,e_0)$ onto an open neighbourhood of\/
$\hat N^\circ_\pm$ in $\hat{\mathcal S}_*$; its restriction to $e=0$ is a diffeomorphism
onto $\hat N^\circ_\pm$. In these coordinates, with $x=(a,b)$ and with $B_\pm$ extended
so that it does not depend on $e$,
\begin{equation}\label{eq:fx-box}
 \mathsf b_\pm^*\Lambda_0=dB_\pm+b\,da+e\,ds,\qquad
 \mathsf b_\pm^*\,d\Lambda_0=db\wedge da+de\wedge ds ,
\end{equation}
and
\begin{equation}\label{eq:fx-seam}
 \mathsf b_\pm(s+d,x,e)=T_d\,\mathsf b_\pm\bigl(s,f(x),e\bigr),\qquad
 B_\pm(s+d,x)=B_\pm\bigl(s,f(x)\bigr)+\mathsf L_0(x) .
\end{equation}
\end{lemma}

\begin{proof}
By Lemma~\ref{lem:fx-sides}\,(c) the reading of the label at the index $0$ is, for every
$s$, a diffeomorphism of the slice of\/ $\hat N^\circ_\pm$ onto $\Int\fA_{\mathrm f}$, which
depends smoothly on $s$; together with the translation of $p_s$ by $e$ this gives the
first assertion. On $e=0$ the first formula of \eqref{eq:fx-box} is
Lemma~\ref{lem:fx-action}\,(a). When $e$ changes for fixed $(s,x)$, only $p_s$ changes,
and by Proposition~\ref{prop:fx-embedding} the function\/ $\mathcal J$ does not depend on
$p_s$ while\/ $\mathcal E$ increases by $e$; hence
$\Lambda_0=\mathcal J\,dY+\mathcal E\,ds$ at the point\/ $\mathsf b_\pm(s,x,e)$ is the
form at\/ $\mathsf b_\pm(s,x,0)$, pulled back by the projection along $e$, plus $e\,ds$.
The second formula follows. By \eqref{eq:fx-shift} the point of the side at the time
$s+d$ with the label $x$ is the image under $T_d$ of the point at the time $s$ with the
label $f(x)$, and $e^*_\pm$ is invariant under $T_d$; this is the first identity of
\eqref{eq:fx-seam}, and the second is Lemma~\ref{lem:fx-action}\,(b).
\end{proof}

The second identity of \eqref{eq:fx-seam} is the \emph{seam identity}: it fixes the constant
with which the primitives of the form on two consecutive strips of the time are glued.

\subsection{Charts of the ring}\label{ss:fx-charts}
The coordinates $(a,p)$ on the ring may be replaced by other canonical coordinates; this
is necessary, because near the central circle the invariant circles which we meet in
Section~\ref{sec:barrier} are graphs only in coordinates in which the twist of the step has
a definite sign. A \emph{chart of the ring} is a diffeomorphism\/ $\Phi$ of class $C^3$ of
$\Int\fA_{\mathrm f}$ onto an open subset of\/ $\T\times\R$, with the coordinates
$(\theta,r)$, whose lift commutes with the translations by $(1,0)$ and for which
\[
 \Phi^*(r\,d\theta)=p\,da+dG_\Phi
\]
with a function $G_\Phi$ of class $C^3$ on $\Int\fA_{\mathrm f}$. In particular\/ $\Phi$
preserves the area. The identity is the \emph{standard chart}. For a chart\/ $\Phi$ we put
\begin{gather*}
 f_\Phi=\Phi\circ f\circ\Phi^{-1},\qquad
 \mathsf L_\Phi=\bigl(\mathsf L_0+G_\Phi\circ f-G_\Phi\bigr)\circ\Phi^{-1},\\
 B^\Phi_\pm=B_\pm-G_\Phi\circ\pi_\pm,\qquad
 \mathsf b^\Phi_\pm(s,x,e)=\mathsf b_\pm\bigl(s,\Phi^{-1}(x),e\bigr) .
\end{gather*}

\begin{lemma}[change of the chart]\label{lem:fx-chart}
For a chart\/ $\Phi$ of the ring, $d\,\mathsf L_\Phi=f_\Phi^*(r\,d\theta)-r\,d\theta$, and
Lemma~\ref{lem:fx-box} holds with\/ $\mathsf b^\Phi_\pm$, $B^\Phi_\pm$, $f_\Phi$,
$\mathsf L_\Phi$ in place of\/ $\mathsf b_\pm$, $B_\pm$, $f$, $\mathsf L_0$ and with
$x=(\theta,r)$:
\begin{gather*}
 (\mathsf b^\Phi_\pm)^*\Lambda_0=dB^\Phi_\pm+r\,d\theta+e\,ds,\\
 \mathsf b^\Phi_\pm(s+d,x,e)=T_d\,\mathsf b^\Phi_\pm\bigl(s,f_\Phi(x),e\bigr),\qquad
 B^\Phi_\pm(s+d,x)=B^\Phi_\pm\bigl(s,f_\Phi(x)\bigr)+\mathsf L_\Phi(x) .
\end{gather*}
\end{lemma}

\begin{proof}
By \eqref{eq:fx-L0},
$\Phi^*d\,\mathsf L_\Phi=f^*(p\,da+dG_\Phi)-(p\,da+dG_\Phi)
=\Phi^*\bigl(f_\Phi^*(r\,d\theta)-r\,d\theta\bigr)$. In the box coordinates of
Lemma~\ref{lem:fx-box} we have $b\,da=\Phi^*(r\,d\theta)-dG_\Phi$ as forms of the point
$x$, so \eqref{eq:fx-box} gives the first formula. The second is the first identity of
\eqref{eq:fx-seam} for the point\/ $\Phi^{-1}(x)$. By the second one, with
$y=\Phi^{-1}(x)$,
\[
 B^\Phi_\pm(s+d,x)=B_\pm(s,f(y))+\mathsf L_0(y)-G_\Phi(y)
 =B^\Phi_\pm\bigl(s,f_\Phi(x)\bigr)+G_\Phi(f(y))+\mathsf L_0(y)-G_\Phi(y) ,
\]
which is the third formula.
\end{proof}

\subsection{Suspensions}\label{ss:fx-suspension}
An \emph{essential invariant circle} is a set\/ $\Gamma\subset\Int\fA_{\mathrm f}$ with
$f(\Gamma)=\Gamma$ which in some chart of the ring is the graph $\{r=\psi(\theta)\}$ of a
Lipschitz function $\psi$ on\/ $\T$. In this subsection and in the next one such a circle
and such a chart\/ $\Phi$ are fixed, and to simplify the notation we write $(a,b)$, $f$,
$\mathsf L_0$, $B_\pm$, $\mathsf b_\pm$, $\pi_\pm$ for $(\theta,r)$, $f_\Phi$,
$\mathsf L_\Phi$, $B^\Phi_\pm$, $\mathsf b^\Phi_\pm$, $\Phi\circ\pi_\pm$; by
Lemma~\ref{lem:fx-chart} the formulas \eqref{eq:fx-L0}, \eqref{eq:fx-box} and
\eqref{eq:fx-seam} hold for these objects, and for the standard chart nothing changes.
Thus\/ $\Gamma=\{b=\psi(a)\}$. Let $\tilde\Gamma$ be its lift to the plane, and
\[
 W(a)=\int_0^a\psi(t)\,dt,\qquad c_\Gamma=\int_0^1\psi(t)\,dt .
\]
We regard $W$ as a function on $\tilde\Gamma$ and on a neighbourhood of it, which depends
on the angle only; it is of class $C^1$ with a Lipschitz derivative, $W(x+(1,0))=W(x)+
c_\Gamma$, and $dW=b\,da$ at the points of\/ $\tilde\Gamma$ as covectors of the plane. The
\emph{suspensions} of\/ $\Gamma$ are the sets
\[
 A_\pm(\Gamma)=\bigl\{w\in N_\pm:\ \pi_\pm(\hat w)\in\Gamma\bigr\},
\]
where $\hat w$ is a lift of $w$ in the time; by \eqref{eq:fx-shift} the condition does not
depend on the lift, and the suspensions do not depend on the chart.

\begin{proposition}[suspensions]\label{prop:fx-suspension}
Let\/ $\Gamma$ be an essential invariant circle.
\begin{enumerate}[label=\textup{(\alph*)},leftmargin=*]
\item The number
\[
 \aM_\Gamma=W\bigl(f(x)\bigr)-W(x)-\mathsf L_0(x),\qquad x\in\tilde\Gamma,
\]
does not depend on $x$.
\item Each of the sets $A_\pm(\Gamma)$ is a topological torus. Its universal covering is
the plane of the variables $(s,a)$, with the covering map which sends $(s,a)$ to the
projection of the point\/ $\mathsf b_\pm(s,(a,\psi(a)),0)$, and with the group of deck
transformations generated by
\[
 \mathsf G_a(s,a)=(s,a+1),\qquad\mathsf G_s(s,a)=\bigl(s+d,\,g^{-1}(a)\bigr),
\]
where $g$ is the lift of the homeomorphism induced by $f$ on\/ $\Gamma$. Let
$\kappa_s=(1-s/d)\,\mathrm{id}+(s/d)\,g$ for $0\le s\le d$ and
$\kappa_{s+kd}=\kappa_s\circ g^k$, $k\in\Z$; the homeomorphism $(s,a)\mapsto
(s,\kappa_s(a))$ of the plane conjugates\/ $\mathsf G_a$ and\/ $\mathsf G_s$ to the
translations by $(0,1)$ and by $(d,0)$, and $A_\pm(\Gamma)$ is the image of a bi-Lipschitz
embedding of the flat torus $\R^2/(d\Z\times\Z)$ into $T^*\T^2_d$. The projections to\/
$\T^2_d$ of the curves which correspond to\/ $\mathsf G_a$ and\/ $\mathsf G_s$ have the
homology classes of the circle of\/ $Y$ and of the circle of $s$.
\item Let\/ $\mathfrak b_\pm(s,a)=B_\pm\bigl(s,(a,\psi(a))\bigr)+W(a)$, where $B_\pm(s,x)$
is the value of $B_\pm$ at the point\/ $\mathsf b_\pm(s,x,0)$. This function is Lipschitz,
the integral of\/ $\Lambda_0$ along the image of a Lipschitz path of the plane is the
increment of\/ $\mathfrak b_\pm$ along the path, and
\[
 \mathfrak b_\pm\circ\mathsf G_a=\mathfrak b_\pm+c_\Gamma,\qquad
 \mathfrak b_\pm\circ\mathsf G_s=\mathfrak b_\pm-\aM_\Gamma .
\]
\item For every closed Lipschitz curve in $A_\pm(\Gamma)$ whose projection to\/ $\T^2_d$
winds $k$ times along $Y$ and $n$ times along $s$, the integral of\/ $\Lambda_0$ is
$k\,c_\Gamma-n\,\aM_\Gamma$. In particular the two suspensions have the same periods, and
if\/ $\tau_\Gamma$ is the translation
\[
 \tau_\Gamma(Y,s,\mathcal J,\mathcal E)=\bigl(Y,s,\ \mathcal J-c_\Gamma,\ \mathcal E
 +\aM_\Gamma/d\bigr),
\]
then the integral of\/ $\Lambda_0$ over every closed Lipschitz curve in
$\tau_\Gamma(A_+(\Gamma))$ and in $\tau_\Gamma(A_-(\Gamma))$ vanishes.
\end{enumerate}
\end{proposition}

\begin{proof}
(a) The curve $\tilde\Gamma$ is parametrized by $\gamma(a)=(a,\psi(a))$, and
$f(\gamma(a))=\gamma(g(a))$ for the lift of $f$, where $g$ is a homeomorphism of\/ $\R$
with $g(a+1)=g(a)+1$, hence increasing, and $g$, $g^{-1}$ are Lipschitz, because $f$ and
$f^{-1}$ are of class $C^1$ and $\psi$ is Lipschitz. The function
$a\mapsto W(g(a))-W(a)-\mathsf L_0(\gamma(a))$ is Lipschitz. At a point where $\psi$ and
$g$ are differentiable its derivative is
\[
 \psi(g(a))\,g'(a)-\psi(a)-d\,\mathsf L_0(\gamma'(a))
 =\bigl(f^*(p\,da)-p\,da-d\,\mathsf L_0\bigr)(\gamma'(a))=0
\]
by \eqref{eq:fx-L0}. A Lipschitz function whose derivative vanishes almost everywhere is
constant.

(b) By Lemma~\ref{lem:fx-box} the map $(s,a)\mapsto\mathsf b_\pm(s,\gamma(a),0)$, where
the angle of $\gamma(a)$ is taken modulo one, is locally bi-Lipschitz, and its image is
the set of the points of\/ $\hat N^\circ_\pm$ with labels on\/ $\Gamma$. Two points of the
plane have the same image in $N_\pm$ if and only if one is obtained from the other by an
integer translation of $a$ and by a power of the transformation which corresponds to
$T_d$; by \eqref{eq:fx-seam} the latter is\/ $\mathsf G_s$. The maps $\kappa_s$ are
increasing homeomorphisms of\/ $\R$ which commute with the translation by one, because $g$
does, and $\kappa_{s+d}=\kappa_s\circ g$ for all $s$. Hence $\Psi(s,a)=(s,\kappa_s(a))$ is a
homeomorphism of the plane, locally bi-Lipschitz because $g$ and $g^{-1}$ are Lipschitz,
and $\Psi\circ\mathsf G_a$, $\Psi\circ\mathsf G_s$ are the compositions of\/ $\Psi$ with the
translations by $(0,1)$ and by $(d,0)$. So the group generated by\/ $\mathsf G_a$ and\/
$\mathsf G_s$ is free abelian of rank two, it acts freely and properly discontinuously,
and $\Psi$ induces a homeomorphism of the quotient onto the flat torus
$\R^2/(d\Z\times\Z)$. The covering map composed with $\Psi^{-1}$ induces an injective,
continuous and locally bi-Lipschitz map of this compact torus onto $A_\pm(\Gamma)$, which is
therefore a bi-Lipschitz embedding. Along the curve which corresponds
to\/ $\mathsf G_a$ the time is constant and $Y$ increases by one, by
Lemma~\ref{lem:fx-sides}\,(c); the end points of a path which corresponds to\/ $\mathsf G_s$
are $w$ and $T_dw$, which have the same lifted coordinate $Y$, as noted after
\eqref{eq:fx-area}.

(c) Let $t\mapsto(s(t),a(t))$ be a Lipschitz path of the plane. Its image is the image
under\/ $\mathsf b_\pm$ of the Lipschitz path $(s(t),\gamma(a(t)),0)$, and by
\eqref{eq:fx-box} the integral of\/ $\Lambda_0$ along it is the integral of
$dB_\pm+b\,da$ along the latter path, that is, the increment of $B_\pm$ plus the integral
of $\psi(a(t))\,a'(t)$, which is the increment of $W(a(t))$.
The first identity follows from Lemma~\ref{lem:fx-action}\,(c). For the second, by
\eqref{eq:fx-seam} with $x=\gamma(g^{-1}(a))$,
\[
 B_\pm\bigl(s+d,\gamma(g^{-1}a)\bigr)=B_\pm\bigl(s,\gamma(a)\bigr)
 +\mathsf L_0\bigl(\gamma(g^{-1}a)\bigr),
\]
and $W(g^{-1}a)=W(a)-\mathsf L_0(\gamma(g^{-1}a))-\aM_\Gamma$ by (a).

(d) A closed curve lifts to a path of the plane from a point to its image under\/
$\mathsf G_a^k\mathsf G_s^n$, where $k$, $n$ are the winding numbers by (b); the integral is
the increment of\/ $\mathfrak b_\pm$. The translation $\tau_\Gamma$ adds to\/ $\Lambda_0$
the form $-c_\Gamma\,dY+(\aM_\Gamma/d)\,ds$, whose integral over such a curve is
$-k\,c_\Gamma+n\,\aM_\Gamma$.
\end{proof}

By (d) the numbers $c_\Gamma$ and $\aM_\Gamma$ are determined by the periods of\/
$\Lambda_0$ on the suspensions, so they do not depend on the chart in which the circle is
a graph. The role of the seam identity is essential: two Lagrangian tori which are close to each
other need not have the same periods, as the graphs of the forms $0$ and $\tau\,ds$ show,
and for two tori with different periods the argument of Section~\ref{sec:two-tori} gives
nothing. The common periods are a consequence of the fact that both sides are attached to
one invariant surface with one step.

\subsection{Smooth exact approximations}\label{ss:fx-smooth}
The theorem on exact tori which is used in Section~\ref{sec:two-tori} requires smooth
submanifolds. We approximate the suspensions without changing their periods.

\begin{lemma}[smoothing of a Lagrangian torus]\label{lem:fx-smoothing}
Let $L\subset T^*\T^2_d$ be a compact embedded submanifold of dimension two and of class
$C^1$ on which $d\Lambda_0$ vanishes. For every $\eps>0$ there are an embedded submanifold
$L'$ of class $C^\infty$ on which $d\Lambda_0$ vanishes and a diffeomorphism
$\chi:L\to L'$ of class $C^1$ with $\dist(\chi(x),x)<\eps$ such that
$\int_{\chi\circ\gamma}\Lambda_0=\int_\gamma\Lambda_0$ for every closed curve $\gamma$ of
class $C^1$ in $L$.
\end{lemma}

\begin{proof}
\emph{Charts.} We use the affine coordinates of the covering $\R^4$ of $T^*\T^2_d$, in which
$d\Lambda_0$ has constant coefficients. Let $x\in L$. There are linear symplectic
coordinates $(q,p)\in\R^2\times\R^2$ centred at $x$, with $d\Lambda_0=dp\wedge dq$, in which
$T_xL$ is the plane $p=0$. Since $L$ is an embedded submanifold, there are
$\rho_x,\rho_x'>0$ such that the set $O_x=\{|q|<4\rho_x,\ |p|<\rho_x'\}$ projects
injectively to $T^*\T^2_d$ and $L\cap O_x$ is the graph $p=\varsigma(q)$ of a $C^1$ map
over the disc\/ $|q|<4\rho_x$, with\/ $|\varsigma|<\frac12\rho_x'$. The form
$\varsigma\cdot dq$ is closed, hence $\varsigma=\nabla\phi$ with a function $\phi$ of
class $C^2$, and $\Lambda_0=p\cdot dq+dF$ on $O_x$ with a smooth function $F$. Let\/
$\mathsf B_x=\{|q|\le3\rho_x,\ |p|\le\frac34\rho_x'\}$; the compact set $L\setminus O_x$ lies
at a positive distance from it. Finitely many of the sets $L\cap\{|q|<\frac14\rho_x\}$,
say for the points $x_1,\dots,x_\nu$, cover $L$; we write $q_i$, $\rho_i$, $\mathsf B_i$ for
the objects of the chart of $x_i$. We may assume that $\eps$ is so small that a
displacement of a point by less than $\eps$ changes each coordinate $q_i$ by less than
$\frac14\rho_i$.

\emph{One step.} Let $L^\flat$ be a compact embedded submanifold of class $C^1$ on which
$d\Lambda_0$ vanishes and whose part in\/ $\mathsf B_k$ is the graph of the gradient of a
function $\phi$ of class $C^2$ over the disc\/ $|q_k|\le3\rho_k$. Let $\eta$ be a smooth
function of $q_k$, equal to one for\/ $|q_k|\le\rho_k$ and to zero for\/
$|q_k|\ge2\rho_k$, let $\phi_\epsilon$ be the convolution of $\phi$ with a smooth kernel of
radius $\epsilon<\rho_k$, and let $L^\sharp$ be obtained from $L^\flat$ by replacing the
graph of $\nabla\phi$ over the disc by the graph of
$\nabla(\phi+\eta\,(\phi_\epsilon-\phi))$. Since $\phi_\epsilon\to\phi$ in $C^2$ on the disc
of radius $2\rho_k$, for small $\epsilon$ the set $L^\sharp$ is a compact embedded
submanifold of class $C^1$ on which $d\Lambda_0$ vanishes. Let $\chi^\sharp:L^\flat\to
L^\sharp$ be the map which identifies the points of the two graphs over the same $q_k$
and is the identity elsewhere; it is a diffeomorphism of class $C^1$, which tends to the
identity in $C^1$ as $\epsilon\to0$. The manifold $L^\sharp$ is smooth at its points over
the disc\/ $|q_k|\le\rho_k$, and it is smooth at the point $\chi^\sharp(y)$ whenever
$L^\flat$ is smooth at $y$, because the convolution is smooth and $\eta$ is smooth. Over
the disc the restrictions of\/ $\Lambda_0$ to the two graphs are the differentials of the
functions $\phi+F$ and $\phi+\eta\,(\phi_\epsilon-\phi)+F$, evaluated at the points of the
graphs, and these functions coincide for\/ $|q_k|\ge2\rho_k$. Hence the difference between
the pull-back by $\chi^\sharp$ of the restriction of\/ $\Lambda_0$ to $L^\sharp$ and its
restriction to $L^\flat$ is the differential of a $C^1$ function on $L^\flat$, and the
integrals of\/ $\Lambda_0$ over corresponding closed curves coincide.

\emph{The induction.} We put $L_0=L$ and obtain $L_k$ from $L_{k-1}$ by the step in the
chart of $x_k$, $k=1,\dots,\nu$, with the maps $\chi_k:L_{k-1}\to L_k$. The steps are taken so
close to the identity in $C^1$ that for every $i$ the part of $L_k$ in\/ $\mathsf B_i$ is
still the graph of the gradient of a function of class $C^2$ over the disc\/
$|q_i|\le3\rho_i$; this is possible because the property is stable under changes of the
graph over the disc\/ $|q_i|<4\rho_i$ which are small in $C^1$, and the rest of the
manifold stays at a positive distance from\/ $\mathsf B_i$. Moreover the points are moved
at each step by less than $\eps/\nu$ and so little that, with $r_{i,k}=\rho_i(1-k/(2\nu))$, a
point of $L_k$ over the disc\/ $|q_i|\le r_{i,k}$ is the image under $\chi_k$ of a point of
$L_{k-1}$ over the disc\/ $|q_i|\le r_{i,k-1}$. Then, by induction on $k$, the manifold $L_k$
is smooth at its points over the discs\/ $|q_i|\le r_{i,k}$, $i\le k$: for $i=k$ this holds
since $r_{k,k}\le\rho_k$, and for $i<k$ such a point is the image under $\chi_k$ of a point
at which $L_{k-1}$ is smooth. We have $r_{i,\nu}=\frac12\rho_i$. Every point of $L_\nu$ is
the image under $\chi=\chi_\nu\circ\dots\circ\chi_1$ of a point of $L$ over one of the
discs\/ $|q_i|<\frac14\rho_i$, and it is displaced by less than $\eps$; so it lies over the
disc\/ $|q_i|\le\frac12\rho_i$. Hence the manifold $L'=L_\nu$ is of class $C^\infty$.
\end{proof}

\begin{proposition}[smooth approximations]\label{prop:fx-smooth}
Let\/ $\Gamma$ be an essential invariant circle. For every $\eps>0$ there are embedded tori
$L_-,L_+\subset T^*\T^2_d$ of class $C^\infty$ on which $d\Lambda_0$ vanishes, such that:
\begin{enumerate}[label=\textup{(\alph*)},leftmargin=*]
\item the Hausdorff distance between $L_\pm$ and $A_\pm(\Gamma)$ is less than $\eps$;
\item for every closed curve in $L_\pm$ whose projection to\/ $\T^2_d$ winds $k$ times along
$Y$ and $n$ times along $s$, the integral of\/ $\Lambda_0$ is
$k\,c_\Gamma-n\,\aM_\Gamma$, and every pair $(k,n)$ occurs.
\end{enumerate}
Consequently the tori $\tau_\Gamma(L_\pm)$ are closed exact Lagrangian submanifolds of
$T^*\T^2_d$, within $\eps$ of the translated suspensions $\tau_\Gamma(A_\pm(\Gamma))$.
\end{proposition}

\begin{proof}
\emph{The defect.} On a neighbourhood of $\tilde\Gamma$ let
\[
 D(x)=W\bigl(f(x)\bigr)-W(x)-\mathsf L_0(x)-\aM_\Gamma ,
\]
where $W$ depends on the angle only. This function has a Lipschitz differential, it
vanishes on $\tilde\Gamma$, and by \eqref{eq:fx-L0}
\[
 dD=f^*\bigl(dW-b\,da\bigr)-\bigl(dW-b\,da\bigr),\qquad dW-b\,da=(\psi(a)-b)\,da ,
\]
which vanishes at the points of\/ $\tilde\Gamma$, since $f$ preserves this curve. Hence\/
$|D(x)|\le C\,|b-\psi(a)|^2$ near $\tilde\Gamma$.

\emph{Smoothing of the circle.} Let $\psi_h$ and $W_h$ be the convolutions of $\psi$ and
$W$ with an even nonnegative smooth kernel of mass one supported in $[-h,h]$. Then
$W_h'=\psi_h$, $W_h(a+1)=W_h(a)+c_\Gamma$,
\[
 \|\psi_h-\psi\|_\infty\le C\,h,\qquad\|W_h-W\|_\infty\le C\,h^2 ;
\]
the last bound uses that the first moment of the kernel vanishes and that $W'$ is
Lipschitz. Let\/ $\Gamma_h=\{b=\psi_h(a)\}$. We show that $f^{-1}(\Gamma_h)$ is the graph of
a function $v_h$ with $\|v_h-\psi\|_\infty\le Ch$, for small $h$. Let $\mathsf A(a,b)$ be
the angle of the point $f^{-1}(a,b)$. The function $\mathsf A(a,\psi(a))=g^{-1}(a)$ is
increasing and bi-Lipschitz, so almost everywhere
\[
 \partial_a\mathsf A(a,\psi(a))+\partial_b\mathsf A(a,\psi(a))\,\psi'(a)\ge m>0 .
\]
We take the convolution of this inequality with the kernel. Under the integral the
coefficients $\partial_a\mathsf A$, $\partial_b\mathsf A$ at the points
$(a-t,\psi(a-t))$, $|t|\le h$, differ from their values at $(a,\psi_h(a))$ by a quantity
which tends to zero with $h$ uniformly, and $\psi'$ is bounded; the convolution of
$\psi'$ is $\psi_h'$. Hence
$\frac{d}{da}\mathsf A(a,\psi_h(a))\ge\frac12m$ for small $h$, the curve
$f^{-1}(\Gamma_h)$ is parametrized by its angle, and it is the graph of a function $v_h$
with a bounded derivative. It lies within $Ch$ of $f^{-1}(\Gamma)=\Gamma$, which is a
Lipschitz graph; this gives the bound for $v_h-\psi$.

\emph{The corrected defect.} Let $x_h(a)=(a,v_h(a))$, so that $f(x_h(a))\in\Gamma_h$, and
\[
 D_h(a)=W_h\bigl(f(x_h(a))\bigr)-W_h(a)-\mathsf L_0\bigl(x_h(a)\bigr)-\aM_\Gamma .
\]
It is of period one in $a$. At the points of\/ $\Gamma_h$ we have $dW_h=b\,da$, so by
\eqref{eq:fx-L0} the derivative of the first term is $(f^*(b\,da))(x_h')$ and that of the
third is $(f^*(b\,da)-b\,da)(x_h')$; hence
\[
 D_h'=v_h-\psi_h,\qquad\|D_h'\|_\infty\le C\,h,\qquad\|D_h\|_\infty\le C\,h^2 .
\]
For the last bound we compare $D_h(a)$ with $D(x_h(a))$: the difference consists of two
values of $W_h-W$, and\/ $|D(x_h(a))|\le C|v_h(a)-\psi(a)|^2$. Integrating the bound for the
derivative alone would lose the value of the constant, which is needed for the period
along the time.

\emph{The tori.} Let $\chi(s)$, $0\le s\le d$, be a smooth function equal to $0$ near
$s=0$ and to $1$ near $s=d$. For each sign we consider, in the box coordinates of the
side, the surface
\[
 \bigl\{(s,a,b,e):\ 0\le s\le d,\quad b=\psi_h(a)+\chi(s)\,D_h'(a),\quad
 e=\chi'(s)\,D_h(a)\bigr\}
\]
and its image $L^h_\pm$ under\/ $\mathsf b_\pm$ and the projection. Near $s=0$ the surface
is $\{b=\psi_h(a),\ e=0\}$ and near $s=d$ it is $\{b=v_h(a),\ e=0\}$. By
\eqref{eq:fx-seam} the point $(d,x_h(a),0)$ is identified with the point
$(0,f(x_h(a)),0)$, which lies on\/ $\Gamma_h$; so the two ends of the surface are glued
along whole collars, and $L^h_\pm$ is a closed embedded surface of class $C^1$,
parametrized by $(s,a)$ modulo the transformations\/ $\mathsf G_a$ and
$\mathsf G_{s,h}(s,a)=(s+d,a')$, $f(x_h(a'))=(a,\psi_h(a))$; it is a torus. By
\eqref{eq:fx-box} the pull-back of\/ $\Lambda_0$ to the strip is the differential of
\[
 \mathfrak b^h_\pm=B_\pm+W_h(a)+\chi(s)\,D_h(a) ,
\]
so $d\Lambda_0$ vanishes on $L^h_\pm$. The relative height is at most $C_dh^2$ and
$|b-\psi(a)|\le Ch$ on the surface; hence the Hausdorff distance from $L^h_\pm$ to
$A_\pm(\Gamma)$ is at most $C_dh$, with a constant which depends on the fixed system.

\emph{The periods.} Under\/ $\mathsf G_a$ the function\/ $\mathfrak b^h_\pm$ increases by
$c_\Gamma$. Let a path of the strip join the point $(0,a_0)$ to the point $(d,a_1)$ with
$f(x_h(a_1))=(a_0,\psi_h(a_0))$; its ends are identified, and it gives a closed curve of
$L^h_\pm$ which winds once along $s$ and does not wind along $Y$, as in
Proposition~\ref{prop:fx-suspension}\,(b). The increment of\/ $\mathfrak b^h_\pm$ along it
is, by the seam identity \eqref{eq:fx-seam},
\[
 \mathsf L_0\bigl(x_h(a_1)\bigr)+W_h(a_1)+D_h(a_1)-W_h(a_0)=-\aM_\Gamma ,
\]
by the definition of $D_h$, since $W_h(f(x_h(a_1)))=W_h(a_0)$. These two curves generate
the fundamental group of the torus, which gives (b) for $L^h_\pm$. Finally we apply
Lemma~\ref{lem:fx-smoothing} to $L^h_\pm$ with a small $h$ and a small $\eps$. The winding
numbers of corresponding curves are the same, because the identification moves the
points by less than $\eps$. The last assertion follows as in
Proposition~\ref{prop:fx-suspension}\,(d); a compact embedded surface on which
$d\Lambda_0$ vanishes and on which\/ $\Lambda_0$ has zero periods is an exact Lagrangian
submanifold.
\end{proof}

\subsection{Finite coverings}\label{ss:fx-covering}
For an integer $\mu\ge1$ let\/ $\T^2_{d,\mu}=(\R/\mu\Z)\times(\R/\mu d\Z)$ and let
$\mathsf c_\mu:T^*\T^2_{d,\mu}\to T^*\T^2_d$ be the covering induced by the covering of the
bases; the Liouville form of the covering space is $\mathsf c_\mu^*\Lambda_0$, and the
translations $\tau_\Gamma$ lift to translations given by the same formula.

\begin{lemma}\label{lem:fx-covering}
Let $L\subset T^*\T^2_d$ be one of the tori $A_\pm(\Gamma)$, $L_\pm$ of
Propositions~\ref{prop:fx-suspension} and~\ref{prop:fx-smooth} or their images under
$\tau_\Gamma$. Then $\mathsf c_\mu^{-1}(L)$ is a connected compact embedded torus; the
integral of\/ $\mathsf c_\mu^*\Lambda_0$ over a closed curve in it is the integral of\/
$\Lambda_0$ over its projection; and if tori $L^{(i)}$ of this kind converge to $L$ in the
Hausdorff distance, then $\mathsf c_\mu^{-1}(L^{(i)})$ converge to $\mathsf c_\mu^{-1}(L)$.
\end{lemma}

\begin{proof}
The preimage is a covering of $L$ with $\mu^2$ sheets. Closed curves in $L$ realize all
the pairs of winding numbers $(k,n)$, so their lifts join every point of a fibre to
every other point of it, and the preimage is connected; a connected finite covering of a
torus is a torus. The second assertion is the definition of the lifted form, and the
third holds because $\mathsf c_\mu$ is a local isometry and a covering with finitely many
sheets.
\end{proof}

\subsection{The meeting surface and the exclusions}\label{ss:fx-meet}
The lifted meeting set is $\tilde\fM=\hat{\mathcal W}^-\cap\hat{\mathcal W}^+$, and
$\tilde\fM^\circ$ is the set of its points whose two labels $\pi_-(w)$, $\pi_+(w)$ are
defined and lie in $\Int\fA_{\mathrm f}$. For such a point the label read at an admissible
index $n$ lies in $f^n(\Int\fA_{\mathrm f})=\Int\fA_{\mathrm f}$, so its momentum lies at a
distance at least $2$ from the ends of\/ $\mathsf P_*$, and by \textup{(c)} of
Definition~\ref{def:fx-passage} it differs from the coordinate $\lambda_Y$ of the point by
at most $\frac1{10}$; hence $\lambda_Y\in\mathsf J$, and by the remark after
Definition~\ref{def:fx-reduced}
\[
 \tilde\fM^\circ=\hat N^\circ_-\cap\hat N^\circ_+\subset\hat{\mathcal S}_* .
\]
The first exclusion hypothesis for a fold passage is \ref{M1}, with\/ $\fA_{\mathrm f}$ in
place of\/ $\fA$: \emph{at every point of the meeting set whose two labels lie in
$\Int\fA_{\mathrm f}$ the manifolds\/ $\mathcal W^-$ and\/ $\mathcal W^+$ are transverse in\/
$\mathcal S$}.

For a point $w\in\hat{\mathcal W}^\pm_\circ$ the \emph{fibre} $\mathfrak f_\pm(w)$ is the
set of the points of\/ $\hat{\mathcal W}^\pm_\circ$ with the label $\pi_\pm(w)$. In the
parameters $(Q,p)$ of an admissible index the label is $(A^n_\pm(Q,p),p)$, and
$\partial_YA^n_\pm\ne0$; hence $\pi_\pm$ is a submersion, and the fibres are submanifolds of
class $C^1$ and of dimension $m-1$, with the tangent spaces $\ker d\pi_\pm$. The fibre
$\mathfrak f_+(w)$ consists of the points of the section whose solutions follow in the
future the solution of the label of $w$, and similarly for $\mathfrak f_-(w)$ in the past.

\begin{lemma}[the meeting surface]\label{lem:fx-surface}
\begin{enumerate}[label=\textup{(\alph*)},leftmargin=*]
\item The hypothesis \ref{M1} holds if and only if\/ $d(e^*_--e^*_+)\ne0$ at every point
of\/ $N^\circ_-\cap N^\circ_+$, that is, if and only if the sides are transverse in the
reduced section at the meetings with labels in $\Int\fA_{\mathrm f}$.
\item Assume \ref{M1}. Then $\tilde\fM^\circ$ is an embedded surface of class $C^3$ in
$\hat{\mathcal S}_*$, invariant under $T_d$, the maps $\pi_\pm$ are of class $C^3$ on it,
and $(\tilde\fM^\circ,\pi_-,\pi_+)$ is a meeting
surface over the ring in the sense of Section~\ref{ss:wd-meetings}, with\/
$\mathcal D_f=\Int\fA_{\mathrm f}$ and with the step $f$; moreover
$\pi_\pm\circ T_d=f^{-1}\circ\pi_\pm$.
\item Assume \ref{M1}, and let $w\in\tilde\fM^\circ$. The point $w$ does not belong to the
singular set\/ $\Sigma$ of the meeting surface if and only if
\[
 T_w\hat{\mathcal S}=T_w\mathfrak f_+(w)\oplus T_w\hat{\mathcal W}^- ,
\]
and if and only if\/
$T_w\hat{\mathcal S}=T_w\mathfrak f_-(w)\oplus T_w\hat{\mathcal W}^+$.
\end{enumerate}
\end{lemma}

\begin{proof}
(a) Near a point of the meeting set with labels in $\Int\fA_{\mathrm f}$ the traces are the
graphs of the maps $(v_\pm,e_\pm)$ over the space of the variables $(s,Y,z,j)$, of
dimension $m+1$, in the section of dimension $2m$
\textup{(}Lemma~\ref{lem:fx-sides}\,(a)\textup{)}. Two such graphs are transverse at a
common point if and only if the differential of the map $(v_--v_+,\,e_--e_+)$ into
$\R^{m-2}\times\R$ is surjective there. The matrix $\partial_z(v_--v_+)$ is invertible, so
this holds if and only if the differential of $e_--e_+$ does not vanish on the kernel of
the differential of $v_--v_+$. This kernel is the tangent space of the graph of $Z_*$, on
which $e_\pm$ coincide with $e^*_\pm$.

(b) By (a) the set $\{e^*_-=e^*_+\}$ is a surface of class $C^3$ near every point of\/
$\tilde\fM^\circ$, and\/ $\tilde\fM^\circ$ is an open subset of the lifted meeting set,
because the sets $\hat{\mathcal W}^\pm_\circ$ are open in the traces. The maps $\pi_\pm$ are
of class $C^3$ on the traces, which are graphs of class $C^3$
\textup{(}Lemma~\ref{lem:fx-sides}\,(a)\textup{)}; hence their restrictions to the
surface are of class $C^3$, with values in $\Int\fA_{\mathrm f}$, and
$\pi_+^*\omega=d\mathcal A|_{\tilde\fM^\circ}=\pi_-^*\omega$ by \eqref{eq:fx-area}. The step
is a diffeomorphism of $\Int\fA_{\mathrm f}$ onto itself which preserves $\omega$. The
invariance under $T_d$ and the last identity are \eqref{eq:fx-shift}.

(c) By \ref{M1}, $T_w\hat{\mathcal W}^-\cap T_w\hat{\mathcal W}^+=T_w\tilde\fM^\circ$.
Hence
\[
 T_w\mathfrak f_+(w)\cap T_w\hat{\mathcal W}^-
 =\ker d\pi_+\cap T_w\tilde\fM^\circ ,
\]
which is the kernel of the differential of the restriction of $\pi_+$ to the meeting
surface. It is trivial if and only if $w\notin\Sigma$, and the dimensions of the two
spaces on the left are $m-1$ and $m+1$. The second equivalence is the same, since the
singular sets of the two projections coincide.
\end{proof}

The remaining exclusion hypotheses for a fold passage are \ref{M2}--\ref{M4}, \ref{K1},
\ref{K2} of Section~\ref{sec:words} for the meeting surface
$(\tilde\fM^\circ,\pi_-,\pi_+)$, where \ref{M4}, \ref{K1}, \ref{K2} are understood locally,
with respect to the cover of\/ $\tilde\fM^\circ$ by the sets
$\tilde\fM^\circ\cap\{s_1<s<s_1+d\}$, $s_1\in\R$, exactly as in
Section~\ref{ss:ps-labels}. When \ref{M1}--\ref{M4}, \ref{K1}, \ref{K2} hold in this sense
we say that \emph{the fold passage satisfies the exclusions}; these are conditions on the
level $\Lambda_{F,E}$. A regular chart\/ $\mathcal U$ of the meeting surface is
\emph{small} if it lies in one of the sets of the cover. Its branch
\[
 S_{\mathcal U}=\pi_+\circ(\pi_-|_{\mathcal U})^{-1}:\pi_-(\mathcal U)\to\pi_+(\mathcal U)
\]
is an area preserving diffeomorphism of class $C^1$ between open subsets of\/
$\Int\fA_{\mathrm f}$, which sends the past label of a meeting to its future label; for a
small chart \ref{K1}, \ref{K2} hold for $f$ and $S_{\mathcal U}$.

The exclusions do not depend on the chart of the ring: if\/ $\Phi$ is such a chart, then
$(\tilde\fM^\circ,\Phi\circ\pi_-,\Phi\circ\pi_+)$ is a meeting surface over the ring for the
map $f_\Phi$ on\/ $\Phi(\Int\fA_{\mathrm f})$, with the same singular set, its branches are
the maps\/ $\Phi\circ S_{\mathcal U}\circ\Phi^{-1}$, and the hypotheses \ref{M2}--\ref{M4},
\ref{K1}, \ref{K2} for it are equivalent to those for the standard chart, because they are
formulated in terms of differentials, of compositions and of the eigenvalues at fixed
points. Therefore the results of Section~\ref{sec:words} apply to every essential invariant
circle with an irrational rotation number, in a chart of the ring in which it is the graph
of a Lipschitz function; such a chart exists by the definition in
Section~\ref{ss:fx-suspension}.

\begin{lemma}[two circles]\label{lem:fx-two}
Let the fold passage satisfy the exclusions, let\/ $\Gamma_1$, $\Gamma_2$ be essential
invariant circles, equal or not, on each of which $f$ is topologically conjugate to a
rotation by an irrational number, and let $S$ be the branch of a small regular chart.
Then no open arc of\/ $\Gamma_1$ in the domain of $S$ is mapped by $S$ into\/ $\Gamma_2$,
and no open arc of\/ $\Gamma_2$ in the image of $S$ is mapped by $S^{-1}$ into\/ $\Gamma_1$.
\end{lemma}

\begin{proof}
The two assertions are equivalent, by Lemma~\ref{lem:wd-arcs}. Let\/ $\Phi_1$, $\Phi_2$ be
charts of the ring in which the two circles are graphs of Lipschitz functions
\textup{(}Section~\ref{ss:fx-suspension}\textup{)}. We apply
Proposition~\ref{prop:wd-two} to the two rings
$(\mathbb A,f_{\Phi_1},\Phi_1(\Gamma_1))$ and $(\mathbb A,f_{\Phi_2},\Phi_2(\Gamma_2))$,
where\/ $\mathbb A=\T\times\R$, and to the map\/ $\Phi_2\circ S\circ\Phi_1^{-1}$, with $J=1$.
Both circles are minimal. It remains to see that \ref{K1}, \ref{K2} hold for the closed
words of the two rings. When the letters $f_1^j$, $f_2^j$ of such a word are replaced by
$f^j$ and the letters $S^{\pm1}$ of the two rings by those of the branch $S$, we obtain a
word in the letters of the one ring; the closed word is conjugate to it by\/ $\Phi_1$ or
by\/ $\Phi_2$, on the corresponding sets of admissible points. A reduced composable word
goes to a reduced word, because in a
reduced composable word two letters $S^{\pm1}$ are never adjacent and two powers of the
steps are never adjacent \textup{(}proof of Lemma~\ref{lem:wd-closed-group}\textup{)}.
Hence nontrivial closed words go to nontrivial words, and the hypotheses for the closed
words follow from \ref{K1}, \ref{K2} for $f$ and $S$.
\end{proof}

\subsection{Flat circles}\label{ss:fx-flat}
Let $w_\pm(s,Y,j)$ be the point of\/ $\hat N_\pm$ with the coordinates $(s,Y,j)$, and let
$(\mathsf a^n_\pm,\mathsf p^n_\pm)(s,Y,j)$ be its label read at an admissible index $n$,
for a lifted $Y\in\R$; this is the last map of Lemma~\ref{lem:fx-sides}\,(c). By the
proof of that lemma and by \textup{(c)} of Definition~\ref{def:fx-passage}
\begin{equation}\label{eq:fx-monotone}
 \partial_j\mathsf p^n_\pm\ge\tfrac{10}{11}-\tfrac19\cdot\tfrac38\ge\tfrac56,\qquad
 |\partial_j\mathsf a^n_\pm|\le C_A\bigl(\tfrac{10}9+\tfrac1{24}\bigr)
 +\tfrac1{10}\cdot\tfrac38\le\tfrac54\,C_A ,\qquad|\mathsf p^n_\pm-j|\le\tfrac1{10} .
\end{equation}
An essential invariant circle is \emph{flat} if in the standard chart it is a graph\/
$\Gamma=\{b=\psi(a)\}$ and the Lipschitz constant of $\psi$ is at most $1/(4C_A)$. For flat
circles we use the standard chart.

\begin{lemma}[the suspensions of a flat circle]\label{lem:fx-flat}
Let\/ $\Gamma=\{b=\psi(a)\}$ be a flat circle.
\begin{enumerate}[label=\textup{(\alph*)},leftmargin=*]
\item For every $(s,Y)$ and each sign there is exactly one $j=j^\Gamma_\pm(s,Y)\in\mathsf J$
such that the labels of $w_\pm(s,Y,j)$ lie on\/ $\Gamma$. The function $j^\Gamma_\pm$ is
Lipschitz, of period $d$ in $s$ and of period one in $Y$. Thus $A_\pm(\Gamma)$ is the
graph of a Lipschitz section
\[
 (Y,s)\mapsto\bigl(\mathcal J^\Gamma_\pm(Y,s),\mathcal E^\Gamma_\pm(Y,s)\bigr)
\]
of the bundle $T^*\T^2_d\to\T^2_d$.
\item The function\/ $\mathfrak b^\Gamma_\pm(Y,s)=B_\pm(w)+W(\tilde a)$ on the plane of the
lifted variables $(Y,s)$, where $w=w_\pm(s,Y,j^\Gamma_\pm(s,Y))$ and $\tilde a$ is the angle
of the lifted label $\tilde\pi_\pm(w)$, is of class $C^1$,
\[
 d\,\mathfrak b^\Gamma_\pm=\mathcal J^\Gamma_\pm\,dY+\mathcal E^\Gamma_\pm\,ds,\qquad
 \mathfrak b^\Gamma_\pm(Y+1,s)=\mathfrak b^\Gamma_\pm(Y,s)+c_\Gamma,\qquad
 \mathfrak b^\Gamma_\pm(Y,s+d)=\mathfrak b^\Gamma_\pm(Y,s)-\aM_\Gamma .
\]
In particular $D_\Gamma=\mathfrak b^\Gamma_--\mathfrak b^\Gamma_+$ is a function of class
$C^1$ on the torus\/ $\T^2_d$.
\item If\/ $\Gamma'=\{b=\psi'(a)\}$ is another flat circle, then
\[
 |\mathcal J^\Gamma_\pm-\mathcal J^{\Gamma'}_\pm|+|\mathcal E^\Gamma_\pm-\mathcal E^{\Gamma'}_\pm|
 \le C\,\|\psi-\psi'\|_\infty
\]
with a constant $C$ which does not depend on the circles.
\item Let\/ $\Gamma'$ be a flat circle and
$D_{\Gamma,\Gamma'}=\mathfrak b^\Gamma_--\mathfrak b^{\Gamma'}_+$, a function of class $C^1$ on
the plane. If\/ $dD_{\Gamma,\Gamma'}$ vanishes at a point $(Y,s)$, then the points of
$A_-(\Gamma)$ and of $A_+(\Gamma')$ over this point coincide, and their lifts are a
point $w\in\tilde\fM^\circ$ with $\pi_-(w)\in\Gamma$ and $\pi_+(w)\in\Gamma'$.
\end{enumerate}
\end{lemma}

\begin{proof}
(a) Since\/ $\Gamma$ is invariant, the labels of a point read at all the indices lie on\/
$\Gamma$ if one of them does. Fix $(s,Y)$ and an admissible index $n$, and let
$\mathsf g(j)=\mathsf p^n_\pm(s,Y,j)-\psi\bigl(\mathsf a^n_\pm(s,Y,j)\bigr)$. By
\eqref{eq:fx-monotone}, for $j_1<j_2$,
\[
 \mathsf g(j_2)-\mathsf g(j_1)\ge\Bigl(\tfrac56-\tfrac1{4C_A}\cdot\tfrac54\,C_A\Bigr)
 (j_2-j_1)\ge\tfrac12\,(j_2-j_1) .
\]
The values of $\psi$ are momenta of points of the ring, which lie at a distance at least
$2$ from the complement of\/ $\mathsf P_*$, while\/ $|\mathsf p^n_\pm-j|\le\frac1{10}$;
so\/ $\mathsf g$ is negative near the lower end of\/ $\mathsf J$ and positive near the upper
one, and it has exactly one zero. The function\/ $\mathsf g$ depends on $(s,Y)$ in a
Lipschitz way, with a constant which is uniform by the periodicity \ref{ps-b2}; together
with the lower bound for its increments in $j$ this shows that the zero is a Lipschitz
function of $(s,Y)$. The periods follow from \ref{ps-b2}. The functions\/
$\mathcal J^\Gamma_\pm$, $\mathcal E^\Gamma_\pm$ are the values of\/ $\mathcal J$ and\/
$\mathcal E$ at the points $w_\pm(s,Y,j^\Gamma_\pm(s,Y))$.

(b) The map which sends $(Y,s)$ to $(s,\tilde a)$ is a bi-Lipschitz homeomorphism of the
plane onto the plane of Proposition~\ref{prop:fx-suspension}\,(b): it is the composition
of the map $(Y,s)\mapsto w$ and of the reading of the label, and it conjugates the
translations of $Y$ by one and of $s$ by $d$ with\/ $\mathsf G_a$ and\/ $\mathsf G_s$, by the
proof of that proposition. In these coordinates\/ $\mathfrak b^\Gamma_\pm$ is the
function\/ $\mathfrak b_\pm$ of Proposition~\ref{prop:fx-suspension}\,(c), which gives the
two identities. The integral of\/ $\Lambda_0$ along the image in $A_\pm(\Gamma)$ of a
Lipschitz path of the plane is the increment of\/ $\mathfrak b^\Gamma_\pm$, and it is the
integral of\/ $\mathcal J^\Gamma_\pm\,dY+\mathcal E^\Gamma_\pm\,ds$ along the path, because
on the graph of a section the form\/ $\Lambda_0=\mathcal J\,dY+\mathcal E\,ds$ is the
section itself. For the segments which are parallel to the axes this shows that\/
$\mathfrak b^\Gamma_\pm$ has the partial derivatives\/ $\mathcal J^\Gamma_\pm$ and\/
$\mathcal E^\Gamma_\pm$, which are continuous.

(c) Let\/ $\mathsf g$ and\/ $\mathsf g'$ be the functions of the proof of (a) for the two
circles. They differ by at most\/ $\|\psi-\psi'\|_\infty$, and their increments in $j$ are
bounded from below as above; hence\/
$|j^\Gamma_\pm-j^{\Gamma'}_\pm|\le2\|\psi-\psi'\|_\infty$. The functions\/ $\mathcal J$ and
$e^*_\pm$, and the other terms of\/ $\mathcal E$, have bounded derivatives with respect to
$j$.

(d) The function is of class $C^1$ by (b), and
$dD_{\Gamma,\Gamma'}=(\mathcal J^\Gamma_--\mathcal J^{\Gamma'}_+)\,dY
+(\mathcal E^\Gamma_--\mathcal E^{\Gamma'}_+)\,ds$. If it vanishes at a point, the two points
of $T^*\T^2_d$ over this point coincide; since\/ $\Theta$ is injective, they are one point
of\/ $\mathcal S_*$, which lies on both sides and has the labels on\/ $\Gamma$ and
on\/ $\Gamma'$, in $\Int\fA_{\mathrm f}$.
\end{proof}

\begin{proposition}[meetings of two flat circles]\label{prop:fx-pairs}
Let the fold passage satisfy the exclusions, and let\/ $\Gamma_c=\{b=\psi_c(a)\}$ be a flat
circle on which $f$ is topologically conjugate to a rotation by an irrational number.
There are a number $\eps_c>0$ and a closed disc\/ $\mathsf B_c$ of radius less than
$\frac12\min(1,d)$ in the plane of the variables $(Y,s)$ such that for any two flat
circles\/ $\Gamma=\{b=\psi(a)\}$, $\Gamma'=\{b=\psi'(a)\}$ with
\[
 \|\psi-\psi_c\|_\infty<\eps_c,\qquad\|\psi'-\psi_c\|_\infty<\eps_c
\]
there is a point $w\in\tilde\fM^\circ$ over the interior of\/ $\mathsf B_c$ with
$\pi_-(w)\in\Gamma$ and $\pi_+(w)\in\Gamma'$.
\end{proposition}

\begin{proof}
Let $D_c=D_{\Gamma_c}$ be the function of Lemma~\ref{lem:fx-flat}\,(b), let $Z\subset\T^2_d$
be the set of its points of minimum, which is compact and not empty, and let $\hat Z$ be
the preimage of $Z$ in the plane. By Lemma~\ref{lem:fx-flat}\,(d) with\/
$\Gamma'=\Gamma=\Gamma_c$, over every point of $\hat Z$ there is a point of\/
$\tilde\fM^\circ$ with both labels on\/ $\Gamma_c$; this defines a continuous injective map
$\hat w$ of $\hat Z$, taken modulo the translations of $Y$, into $\tilde\fM^\circ$.

\emph{The compact connected subsets of $\hat Z$ are points.} Let $C\subset\hat Z$ be compact and
connected, with more than one point. Replacing $C$ by a smaller set of this kind, which
exists by Lemma~\ref{lem:wd-bump}, we may assume that its diameter is less than one. Then
$\hat w(C)$ is a compact connected subset of the meeting surface with more than one point,
and both its labels lie on\/ $\Gamma_c$. Since the minimal set of $f$ on\/ $\Gamma_c$ is the
whole circle, this contradicts Theorem~\ref{thm:wd-compact}, which applies by
Lemma~\ref{lem:fx-surface}\,(b).

\emph{A strict gap.} Let $x_0\in\hat Z$ and let\/ $\mathsf B_c$ be a closed disc with the
centre $x_0$ and a radius $\rho<\frac12\min(1,d)$. The set $X=\hat Z\cap\mathsf B_c$ is
compact and all its components, being compact and connected, are points. By
Lemma~\ref{lem:wd-qc} the point $x_0$ is the
intersection of the subsets of $X$ which are open and closed in $X$ and contain it; their
complements cover the compact set $X\cap\partial\mathsf B_c$, so there is a set
$X_0\subset X$, open and closed in $X$, with $x_0\in X_0$ and
$X_0\cap\partial\mathsf B_c=\varnothing$. Let $\delta'$ be half the distance from $X_0$ to
the compact set $(X\setminus X_0)\cup\partial\mathsf B_c$, and let $V$ be the open
$\delta'$-neighbourhood of $X_0$. Its closure lies in the interior of the disc, its boundary is a compact set which
does not meet $\hat Z$, and $x_0\in V$. Hence
\[
 \gamma_V=\min_{\partial V}D_c-\min D_c>0 .
\]

\emph{Two circles.} Let\/ $\Gamma$, $\Gamma'$ be as in the statement. We normalize the
function $D_{\Gamma,\Gamma'}$ of Lemma~\ref{lem:fx-flat}\,(d) by
$D_{\Gamma,\Gamma'}(x_0)=D_c(x_0)$; a constant does not change its differential.
Integrating $dD_{\Gamma,\Gamma'}-dD_c$ along the segments from $x_0$, by
Lemma~\ref{lem:fx-flat}\,(c) we get\/
$|D_{\Gamma,\Gamma'}-D_c|\le4C\rho\,\eps_c$ on the disc. Let $\eps_c$ be so small that this
is less than $\frac12\gamma_V$. Then
\[
 D_{\Gamma,\Gamma'}(x_0)<\min D_c+\tfrac12\gamma_V<\min_{\partial V}D_{\Gamma,\Gamma'} ,
\]
so the minimum of $D_{\Gamma,\Gamma'}$ over the closure of $V$ is attained at a point of
$V$, at which the differential vanishes. Lemma~\ref{lem:fx-flat}\,(d) gives the point $w$.
\end{proof}

The proposition is the counterpart, for the passage of a fold, of
Propositions~\ref{prop:ps-gap} and~\ref{prop:ps-classes}. No twist of the labels is used:
the suspensions of a flat circle are graphs over the torus of the angles $(Y,s)$, the
difference of their primitives is a function on this torus because the two suspensions
have the same periods, and its critical points are meetings.

A \emph{regular family of circles} is a family of flat circles\/
$\Gamma_t=\{b=\psi_t(a)\}$, $t\in\mathsf D$, where\/ $\mathsf D\subset\R$ is a closed bounded
set of positive measure, such that $f$ on each\/ $\Gamma_t$ is topologically conjugate to a
rotation by an irrational number and, for some $\eta_\circ<1$ and a sign $\sigma_\circ$,
\begin{equation}\label{eq:fx-family}
 (1-\eta_\circ)\,(t'-t)\le\sigma_\circ\bigl(\psi_{t'}(a)-\psi_t(a)\bigr)
 \le(1+\eta_\circ)\,(t'-t)\qquad(t<t'\text{ in }\mathsf D,\ a\in\T) .
\end{equation}
The circles of a regular family are pairwise disjoint and ordered as their parameters,
and for a compact set\/ $\mathsf D'\subset\mathsf D$ and an interval $I$ of the angles the
union of the arcs of the circles\/ $\Gamma_t$, $t\in\mathsf D'$, over $I$ has an area at
least $(1-\eta_\circ)\,|\mathsf D'|\,|I|$, by the theorem of Fubini. A \emph{point of
density} of\/ $\mathsf D$ is a point $t\in\mathsf D$ at which the Lebesgue density of\/
$\mathsf D$ is equal to one, that is, $|\mathsf D\cap(t-\delta,t+\delta)|/(2\delta)\to1$
as $\delta\to0$. By the density theorem of Lebesgue almost every point of\/ $\mathsf D$ is
a point of density. If $t$ is a point of density, then for every $\delta>0$ each of the
sets\/ $\mathsf D\cap(t-\delta,t)$ and\/ $\mathsf D\cap(t,t+\delta)$ has a positive
measure, and almost all of its points are points of density; in particular $t$ is a limit
of points of density from both sides, and\/ $\mathsf D\cap[t-\delta,t+\delta]$ is a
compact set of positive measure.

\begin{lemma}[regular meetings]\label{lem:fx-regular}
Let the fold passage satisfy the exclusions, let\/ $(\Gamma_t)_{t\in\mathsf D}$ be a regular
family of circles and $c$ a point of density of\/ $\mathsf D$. For every $\eps'>0$ there
are points of density $u,v$ of\/ $\mathsf D$ with\/ $|u-c|<\eps'$, $|v-c|<\eps'$, and a
point $w\in\tilde\fM^\circ\setminus\Sigma$ over the disc\/ $\mathsf B_c$ of
Proposition~\ref{prop:fx-pairs} for\/ $\Gamma_c$, such that $\pi_-(w)\in\Gamma_u$ and
$\pi_+(w)\in\Gamma_v$.
\end{lemma}

\begin{proof}
Let $\eps_c$ be the number of Proposition~\ref{prop:fx-pairs} for\/ $\Gamma_c$, and let\/
$\mathsf D'$ be the set of the points of density $t$ of\/ $\mathsf D$ with\/
$|t-c|<\min(\eps',\frac12\eps_c)$; it has a positive measure. By \eqref{eq:fx-family},
$\|\psi_t-\psi_c\|_\infty<\eps_c$ for $t\in\mathsf D'$. Hence for every pair
$(u,v)\in\mathsf D'\times\mathsf D'$ there is a point $w_{u,v}\in\tilde\fM^\circ$ over the
disc with $\pi_-(w_{u,v})\in\Gamma_u$ and $\pi_+(w_{u,v})\in\Gamma_v$.

Let\/ $\mathcal Y$ be the union of the circles of the family, and for $x\in\mathcal Y$ let
$t(x)$ be the parameter of the circle through $x$. If $x=(a,b)$ and $x'=(a',b')$ are
points of\/ $\mathcal Y$, then by \eqref{eq:fx-family}
\[
 (1-\eta_\circ)\,|t(x)-t(x')|\le|\psi_{t(x)}(a)-\psi_{t(x')}(a)|
 \le|b-b'|+\frac{|a-a'|}{4C_A} ;
\]
so the function $t$ is Lipschitz on\/ $\mathcal Y$. By \ref{M2} the singular set\/ $\Sigma$
is empty or a submanifold of dimension one and of class $C^1$ of the surface; so it is
the union of countably many sets $\gamma_i([0,1])$, where $\gamma_i:[0,1]\to\tilde\fM^\circ$
are maps of class $C^1$. Let $T_i$ be the set of the $\theta\in[0,1]$ with
$\pi_-(\gamma_i(\theta))\in\mathcal Y$ and $\pi_+(\gamma_i(\theta))\in\mathcal Y$. The map
\[
 \theta\mapsto\bigl(t(\pi_-(\gamma_i(\theta))),\,t(\pi_+(\gamma_i(\theta)))\bigr)
\]
of $T_i$ into the plane is Lipschitz, with a constant $L_i$. For every integer $k\ge1$ its
image is covered by $k$ sets of diameter at most $L_i/k$, so its area is at most
$\pi L_i^2/k$; hence the image has the area zero. Therefore there is a pair
$(u,v)\in\mathsf D'\times\mathsf D'$ which is the image of no point of\/ $\Sigma$. The
point $w_{u,v}$ does not belong to\/ $\Sigma$.
\end{proof}

\subsection{The ends of the fold}\label{ss:fx-ends}
The passage of a fold starts and arrives at two stations which lie on the two sides of
the fold point, at the cuts of the fold strip. We recall what
Proposition~\ref{prop:fc-ends} gives there. For $\varepsilon=\pm1$ let
$p^\varepsilon=\varepsilon H/d$ and $\sigma_\varepsilon=\varepsilon\,\sign c(E)$, let\/
$\mathfrak T^\varepsilon$ be the twist chart\/ $\mathfrak T_{1,\varepsilon}$ of that
proposition, and $\tilde p^\varepsilon=\sigma_\varepsilon p^\varepsilon$.
\begin{enumerate}[label=\textup{(E\arabic*)},leftmargin=*]
\item\label{fx-E1} The chart\/ $\mathfrak T^\varepsilon$ is the restriction of the fold chart
to the \emph{end window}\/ $|p-p^\varepsilon|<15$, written with the momentum
$\tilde p=\sigma_\varepsilon p$; it is a twist chart with the sign $\sigma_\varepsilon$
whose function $\tilde{\mathsf h}$ satisfies
$b_f\le\tilde{\mathsf h}''\le\mathsf t_+$, its step is $f$ written in the coordinates
$(a,\tilde p)$, and Lemma~\ref{lem:ring-gf} applies to it with the intervals of radii $13$
and $11$ around $\tilde p^\varepsilon$
\textup{(}Lemma~\ref{lem:fc-window}, Proposition~\ref{prop:fc-ends}\,(a)\textup{)}.
\item\label{fx-E2} The chart\/ $\mathfrak T^\varepsilon$ has a ring\/ $\fA^\varepsilon$, the
\emph{end ring}, whose edges are circles of Theorem~\ref{thm:ring-kam} with
$\epsilon\le\frac18$ and with centres in $\tilde p^\varepsilon+[-\frac{21}4,-\frac{19}4]$
and $\tilde p^\varepsilon+[\frac{19}4,\frac{21}4]$; the classes $\tilde c$ with\/
$|\tilde c-\tilde p^\varepsilon|\le3$ are $\frac12$-inner classes of this ring, and the gap
condition \eqref{eq:ring-gap} holds with $\delta_g=1$
\textup{(}Proposition~\ref{prop:fc-ends}\,(b)\textup{)}. In the coordinates $(a,p)$ the
end ring lies in $\Int\fA_{\mathrm f}$, since the edges of the fold ring lie near
$\pm2H/d$ and $H/d\ge30$ \textup{(}Figure~\ref{fig:fold-ring}\textup{)}.
\item\label{fx-E3} If\/ $\Reg$ satisfies the periodic exclusions, then for every rational
number $M/q$ in lowest terms with
$|M/q-\Omega_{1,\varepsilon}|<d\,|\Omega'_{1,\varepsilon}|$ the minimizing cycle of the type
$(M,q)$ of\/ $\mathfrak T^\varepsilon$ is the anchor of an interior class of a rational
plateau of\/ $\mathfrak T^\varepsilon$ and an anchor of the station of the edge at the cut,
which is a station near the fold in the sense of Section~\ref{ss:fc-ends}
\textup{(}Proposition~\ref{prop:fc-ends}\,(c)\textup{)}. The stations at the cuts are the
\emph{end stations} of the fold.
\end{enumerate}
We also assume that the error of the fold chart is so small that
Theorem~\ref{thm:ring-kam} applies to\/ $\mathfrak T^\varepsilon$ with
$p_1=p_2=\tilde p^\varepsilon$, $\varrho=\frac12$, $\gamma_{\mathrm K}=\frac12$ and with
\begin{equation}\label{eq:fx-epsflat}
 \epsilon=\epsilon_\flat=\min\Bigl(\frac18,\frac1{4C_A}\Bigr) .
\end{equation}
The number $C_A$ is determined by the loops of the strong systems, so this is a
condition on the error $\xi_{\mathrm w}$ of the same kind as those of
Proposition~\ref{prop:fc-ends}. The theorem gives a closed set\/
$\mathsf D^\varepsilon\subset\tilde p^\varepsilon+[-\frac12,\frac12]$ of measure at least
$\frac12$ and circles\/ $\Gamma(t)$, $t\in\mathsf D^\varepsilon$, of the step of\/
$\mathfrak T^\varepsilon$. In the coordinates $(a,p)$ they are the circles
\[
 \Gamma^\varepsilon_t=\bigl\{p=\sigma_\varepsilon\bigl(t+u_t(a)\bigr)\bigr\},
 \qquad t\in\mathsf D^\varepsilon ,
\]
which form a regular family with $\eta_\circ=\epsilon_\flat$ and
$\sigma_\circ=\sigma_\varepsilon$, by (a) and (b) of the theorem; they lie in the end ring.
The rotation number of\/ $\Gamma^\varepsilon_t$ is $d\,\tilde{\mathsf h}'(t)$, and by
\eqref{eq:fc-h}
\begin{equation}\label{eq:fx-endrot}
 \bigl|d\,\tilde{\mathsf h}'(t)-\Omega_{1,\varepsilon}
 -d\,|\Omega'_{1,\varepsilon}|\,(t-\tilde p^\varepsilon)\bigr|\le C\,\bigl(d^2+d\,\bar d\bigr)
 \qquad(|t-\tilde p^\varepsilon|\le1) ,
\end{equation}
where $\bar d\ge d$ is the number of \eqref{eq:fc-sizes} \textup{(}$\bar d=d$ for
$n=3$\textup{)} and $C$ depends only on the design data: the term $C\,d^2$ bounds the
remainder of the Taylor formula for $\Omega$, and the term $C\,d\,\bar d$ the second term of
the first formula of \eqref{eq:fc-h}, which is at most $C_{\mathrm w}d\,\bar d$, as in the
proof of Proposition~\ref{prop:fc-ends}\,\textup{(b)}. We assume that $d$ and $\bar d$ are
so small that the right-hand side is less than $\frac14d\,|\Omega'_{1,\varepsilon}|$; since
$d\le\bar d$ and $|\Omega'_{1,\varepsilon}|\ge2b_f$ by \eqref{eq:fc-b0}, this holds if
$4C\,\bar d<b_f$, which is one of the conditions of the last step \ref{O11} on the
amplitude. A circle\/ $\Gamma^\varepsilon_t$ whose parameter is a point of density of\/
$\mathsf D^\varepsilon$ is called a \emph{circle of the end}
$\varepsilon$.

For a periodic point $\zeta$ of $f$ in $\Int\fA_{\mathrm f}$ of a period $q$, hyperbolic
as a fixed point of $f^q$, the \emph{unstable curve} of $\zeta$ is the set of the points
$y\in\Int\fA_{\mathrm f}$ with $f^{-kq}(y)\to\zeta$ as $k\to+\infty$, and the \emph{stable
curve} is defined with $f^{kq}$; as in Section~\ref{ss:ch-arcs} they are increasing unions
of embedded arcs of class $C^1$, the images of a local unstable, respectively stable, arc
of $\zeta$ under the powers of $f^{q}$, respectively of $f^{-q}$. A \emph{compact arc} of
such a curve is a compact subarc of one of these embedded arcs; thus it is compact in the
topology of the curve itself. A set\/ \emph{crosses} an essential invariant circle if
it has points in both components of the complement of the circle in
$\Int\fA_{\mathrm f}$.

\begin{definition}[end data]\label{def:fx-ends}
\emph{Entrance data} at the end $\varepsilon$ consist of a small regular chart with the
branch $S:\mathcal D\to\mathcal D'$, of a circle $C_{\mathrm i}$ of the end $\varepsilon$,
of an anchor $\gamma_P$ of the end station, with the periodic orbit\/ $\mathfrak o_P$ of
$f$ which corresponds to it, and of a compact arc $\beta_P\subset\mathcal D$ of class
$C^1$ of the unstable curve of a point of\/ $\mathfrak o_P$, such that the two end points
of the arc $S(\beta_P)$ lie in different components of the complement of $C_{\mathrm i}$.

\emph{Exit data} at the end $\varepsilon$ consist of a small regular chart with the branch
$S:\mathcal D\to\mathcal D'$, of a circle $C_{\mathrm o}$ of the end $\varepsilon$ and a
number $\delta_{\mathrm o}>0$, of an anchor $\gamma_Q$ of the end station, with its
periodic orbit\/ $\mathfrak o_Q$, and of a compact arc $\beta_Q\subset\mathcal D'$ of class
$C^1$ of the stable curve of a point of\/ $\mathfrak o_Q$, such that the two end points of
the arc $S^{-1}(\beta_Q)$ lie in different components of the complement of every
circle\/ $\Gamma^\varepsilon_t$ with $t\in\mathsf D^\varepsilon$,
$|t-t_{\mathrm o}|<\delta_{\mathrm o}$, where $t_{\mathrm o}$ is the parameter of
$C_{\mathrm o}$.
\end{definition}

Thus at the entrance some meetings lead from the unstable curve of the anchor to the
circle $C_{\mathrm i}$, and they cannot be removed by a small deformation of this curve.
At the exit some meetings lead from each of the circles close to $C_{\mathrm o}$ to the
stable curve of the anchor; these circles cover a set of positive area near every point
of $C_{\mathrm o}$ \textup{(}Figure~\ref{fig:fold-ends}\textup{)}.

\input{figures/fig-fold-ends}

\begin{proposition}[the end data exist]\label{prop:fx-ends}
Let\/ $\Reg$ satisfy the periodic exclusions \ref{Pe1}--\ref{Pe3} and let the fold
passage satisfy the exclusions. Then at each end there are entrance data and exit data.
\end{proposition}

\begin{proof}
We fix the end and omit the index $\varepsilon$. The positions of points with respect to
the circles of the end do not depend on the choice of the momentum $p$ or $p'$, and we
say that a point lies above a circle\/ $\Gamma_t$ if it lies in the component of the
complement which contains the circles with larger parameters.

\emph{A regular meeting between two circles.} Let $c$ be a point of density of\/
$\mathsf D$. By Lemma~\ref{lem:fx-regular} there are points of density $u$, $v$ and a point
$w_0\in\tilde\fM^\circ\setminus\Sigma$ with $x=\pi_-(w_0)\in\Gamma_u$ and
$\pi_+(w_0)\in\Gamma_v$. Let\/ $\mathcal U$ be a small regular chart which contains $w_0$,
with the branch $S:\mathcal D\to\mathcal D'$; we take it so small that\/ $\mathcal D$ and\/
$\mathcal D'$ lie in the end ring. Then $S(x)\in\Gamma_v$.

\emph{The entrance.} By Lemma~\ref{lem:fx-two} no open arc of\/ $\Gamma_u$ is mapped by $S$
into\/ $\Gamma_v$. Hence there is a point $y\in\Gamma_u$, as close to $x$ as we wish, with
$S(y)\notin\Gamma_v$; we take it so close that the arc of\/ $\Gamma_u$ between $x$ and $y$
lies in\/ $\mathcal D$, and we denote by $I$ the interval of the lifted angles of this
arc. Suppose that $S(y)$ lies above\/ $\Gamma_v$; the other case is symmetric. Since $v$ is
a point of density, there is $t_{\mathrm i}\in\mathsf D$, a point of density, with
$t_{\mathrm i}>v$ and so close to $v$ that $S(y)$ lies above\/ $\Gamma_{t_{\mathrm i}}$. We
put $C_{\mathrm i}=\Gamma_{t_{\mathrm i}}$. The point $S(x)$ lies below $C_{\mathrm i}$ and
the point $S(y)$ above it. By continuity there are neighbourhoods of $x$ and of $y$ in\/
$\mathcal D$ whose images lie below, respectively above, $C_{\mathrm i}$. We choose
$t_-<u<t_+$ in\/ $\mathsf D$ so close to $u$ that the closed quadrangle\/ $\Pi$ between the
circles\/ $\Gamma_{t_-}$ and\/ $\Gamma_{t_+}$ over the interval $I$ lies in\/ $\mathcal D$ and
its two sides over the ends of $I$ lie in these neighbourhoods.

\emph{The anchor.} We work in the chart\/ $\mathfrak T$ of \ref{fx-E1}, with the map $F$
of Lemma~\ref{lem:ring-gf}, which coincides with $f$ on the end ring. The rotation
numbers $d\,\tilde{\mathsf h}'(t_\pm)$ of the circles\/ $\Gamma_{t_-}$, $\Gamma_{t_+}$ are
different. We take a rational number $M/q$ strictly between them. By \eqref{eq:fx-endrot}
it satisfies\/ $|M/q-\Omega_{1,\varepsilon}|<d\,|\Omega'_{1,\varepsilon}|$. By \ref{fx-E3} the
minimizing cycle of the type $(M,q)$ is the anchor of an interior class of a rational
plateau and an anchor $\gamma_P$ of the end station; it is a hyperbolic cycle in $\Reg$ by
Proposition~\ref{prop:ring-classes}\,(c).
By Lemma~\ref{lem:tw-between}\,(b) its periodic orbit\/ $\mathfrak o_P$ and the unstable and
stable curves of its points lie strictly between\/ $\Gamma_{t_-}$ and\/ $\Gamma_{t_+}$. As in
the proof of Proposition~\ref{prop:models-arrow}, by
Proposition~\ref{prop:tw-plateau}\,(d), by \ref{Pe3} and by
Proposition~\ref{prop:ring-cycles}\,(a) the hypotheses of Proposition~\ref{prop:ch-arcs}
hold for this orbit and for the strip between the two circles. Hence the unstable curve
of a lifted point of\/ $\mathfrak o_P$ contains a compact arc whose angular extent is
greater than one plus the length of $I$. This arc passes over an integer translate of
$I$; its part between its last point over one end of the translate and the first later
point over the other end lies over the translate and joins the two sides of the
translated quadrangle. Translating it back we obtain an arc $\beta_P\subset\Pi$ of the
unstable curve of a point of\/ $\mathfrak o_P$ whose end points lie on the two sides of\/
$\Pi$ over the ends of $I$. The end points of $S(\beta_P)$ lie below and above
$C_{\mathrm i}$. These are entrance data.

\emph{The exit.} We exchange the roles of the two labels. By Lemma~\ref{lem:fx-two} there
is a point $y'\in\Gamma_v$, as close to $S(x)$ as we wish, with
$S^{-1}(y')\notin\Gamma_u$. Let $I'$ be the interval of the lifted angles of the arc of\/
$\Gamma_v$ between $S(x)$ and $y'$, which lies in\/ $\mathcal D'$. Suppose that
$S^{-1}(y')$ lies above\/ $\Gamma_u$. We choose a point of density $t_{\mathrm o}>u$ so
close to $u$ that $S^{-1}(y')$ lies above\/ $\Gamma_{t_{\mathrm o}}$, put
$C_{\mathrm o}=\Gamma_{t_{\mathrm o}}$, and choose $\delta_{\mathrm o}>0$ so small that for\/
$|t-t_{\mathrm o}|<\delta_{\mathrm o}$ the point $x$ lies below\/ $\Gamma_t$ and the point
$S^{-1}(y')$ above it, together with their neighbourhoods in\/ $\mathcal D$. Then we
choose $t'_-<v<t'_+$ in\/ $\mathsf D$ so close to $v$ that the quadrangle\/ $\Pi'$ between\/
$\Gamma_{t'_-}$ and\/ $\Gamma_{t'_+}$ over $I'$ lies in\/ $\mathcal D'$ and the images under
$S^{-1}$ of its two sides over the ends of $I'$ lie in these neighbourhoods. The anchor
$\gamma_Q$ is obtained as above from a rational number strictly between the rotation
numbers of\/ $\Gamma_{t'_-}$ and\/ $\Gamma_{t'_+}$, and the arc $\beta_Q\subset\Pi'$ is a part
of the stable curve of a point of its periodic orbit which joins the two sides of\/
$\Pi'$ over the ends of $I'$. The end points of $S^{-1}(\beta_Q)$ lie below and above
every circle\/ $\Gamma_t$ with $t\in\mathsf D$, $|t-t_{\mathrm o}|<\delta_{\mathrm o}$. These
are exit data.
\end{proof}

The thin strips between the circles\/ $\Gamma_{t_\pm}$ and the length of the arcs are chosen
for the given system and the given energy, without any uniformity, as in
Section~\ref{ss:models-arrow}. The entrance data and the exit data of one end are
obtained from one regular meeting; in the passage of the fold the entrance data of one
end are used together with the exit data of the other end.
}{}
\IfFileExists{sections/45-barrier.tex}{\section{The barrier}\label{sec:barrier}

Suppose that the passage through a fold fails: some point of the stable set of the
entrance anchor has a neighbourhood which no orbit leaves towards the exit anchor. In this
section we show that the fold ring then contains an invariant circle, the \emph{barrier},
which separates the two ends, and that the regular meetings respect this circle in one
direction: a regular meeting whose future label lies on the barrier has its past label in a
closed invariant set which does not meet a region adjacent to the barrier on the side of the
entrance. In Section~\ref{sec:fold-passage} this one-sided prohibition is shown to be
incompatible with the rigidity of exact Lagrangian tori of Section~\ref{sec:two-tori}.

The barrier is built from the support of the area measure on the set of the points of the
ring whose strong stable discs lie in the closure of the stable set of the exit anchor:
together with a strip at the exit, this support separates a region adjacent to the exit
from the entrance, and the barrier is the boundary of this region. The argument has three
parts: a backward inclination lemma, which shows that this set, taken up to sets of zero
area, is invariant and closed under the branches of the meetings in the backward direction; the
behaviour at the two ends; and a theorem of Birkhoff, applied on a half of the ring where the
twist has a strict sign, which shows that the boundary of the region of the entrance is a
Lipschitz graph.

\subsection{Setting and result}\label{ss:br-setting}
We keep the setting of Section~\ref{ss:fx-setting}: a fold point of a route, an energy
$E\in\cI$ and the fold chart\/ $\mathfrak F=\mathfrak F(E)$ on the torus of the angles
\textup{(}Lemma~\ref{lem:fc-torus}\textup{)} are fixed, with the reduced chart
$(\mathbb V,\vartheta,d,\Xi)$, its domain $\widetilde{\mathcal V}$, the Hamiltonian
$\mathcal K$, the embedding $\imath$, the fibres\/ $\mathsf W^s$, $\mathsf W^u$ and the
constants $\mu_f$, $C_f$, $r_f$ of \ref{T4r}; the reduced chart is that of
Lemma~\ref{lem:fc-torus}\,(b), on the torus of the angles, and its map\/ $\Xi$ is injective.
The step is $f$,
the fold ring is\/ $\fA_{\mathrm f}$, the area form is $\omega=dp\wedge da$, and $\mu$
denotes the measure of area on\/ $\fA_{\mathrm f}$; it is finite and invariant under $f$. We
use the conventions (i)--(iv) of Section~\ref{ss:ps-setting} \textup{(}lifted time
$\widehat{\mathcal V}$, the flow $\Phi^t$ of the system of the chart, the shift $T_d$, the
restricted flow $\varphi_{t_1,t_0}$\textup{)}, a fold passage as in
Definition~\ref{def:fx-passage} with its labels $\pi_\pm$, the reduced section and the
lifted meeting set\/ $\tilde\fM^\circ$ of Section~\ref{ss:fx-meet}, the singular set\/
$\Sigma$ and the small regular charts with their branches. By the remark on the smoothness in
the time in Section~\ref{ss:fx-setting}, the maps\/ $\imath$, $\mathsf W^s$, $\mathsf W^u$,
the flow and the step are of class $C^3$. Below less is used: the maps\/ $\imath(0,\cdot)$,
$\mathsf W^s(0,\cdot,\cdot)$ and\/ $\mathsf W^u(0,\cdot,\cdot)$ at the fixed time $0$ are of
class $C^2$, and the maps\/ $\Phi^t$ are of class $C^2$ in the space variables. The first
is the smoothness of the surface and of the fibres at a fixed time of
Theorems~\ref{thm:hyp} and~\ref{thm:fibres}\,(b), carried to the fold chart by its changes
of variables; the second holds because the Hamiltonian\/ $\mathcal K$ is of class $C^3$ in
the space variables.

The energy $E\in\cI$ is \emph{tuned}, and we use the objects of the target statement
Theorem~\ref{thm:ft-ring} of Section~\ref{sec:fold-tuning}, and only what this statement
asserts: the central circle\/ $\Gamma_0\subset\Int\fA_{\mathrm f}$, on which $f$ is
conjugate to the rotation by a Diophantine number; the central chart\/ $\Phi_{\mathrm c}$,
a chart of the ring of class $C^3$ in the sense of Section~\ref{ss:fx-charts}, with the
coordinates $(\theta,r)$, in which\/ $\Gamma_0=\{r=r_{\mathrm c}\}$, where $r_{\mathrm c}$
is the number denoted by $r_0$ in Theorem~\ref{thm:ft-ring} \textup{(}the letter $r_0$
denotes the radius of the section of the fold passage,
Definition~\ref{def:fx-passage}\textup{)}, and the lift
$(\theta_1,r_1)=f_{\mathrm c}(\theta,r)$ of\/ $f_{\mathrm c}=\Phi_{\mathrm c}f\Phi_{\mathrm
c}^{-1}$ satisfies
\begin{equation}\label{eq:br-twist}
 \sign\partial_r\theta_1=\sign c(E)\cdot\sign(r-r_{\mathrm c})\qquad(r\ne r_{\mathrm c})
\end{equation}
at all the points of\/ $\Phi_{\mathrm c}(\Int\fA_{\mathrm f})$; on each side of\/ $\Gamma_0$
a sequence of \emph{approximating circles}, essential invariant circles which are graphs of
$C^1$ functions in the central chart, on each of which $f$ is conjugate to an irrational
rotation, and which converge to\/ $\Gamma_0$ uniformly; the circles of the two ends and the
edges of the end rings are graphs of $C^1$ functions in the central chart, and the two end
rings lie on different sides of\/ $\Gamma_0$.

\begin{enumerate}[label=\textup{(H\arabic*)},leftmargin=*]
\item\label{br-H1} $E\in\cI$ is tuned; $\Reg$ satisfies the periodic exclusions
\ref{Pe1}--\ref{Pe3}; the fold passage satisfies the exclusions
\textup{(}Section~\ref{ss:fx-meet}\textup{)}.
\item\label{br-H2} At one end $\varepsilon_{\mathrm i}$ entrance data
$(S_{\mathrm i},C_{\mathrm i},\gamma_P,\beta_P)$ are given, and at the other end
$\varepsilon_{\mathrm o}=-\varepsilon_{\mathrm i}$ exit data
$(S_{\mathrm o},C_{\mathrm o},\delta_{\mathrm o},\gamma_Q,\beta_Q)$
\textup{(}Definition~\ref{def:fx-ends}\textup{)}. We write
$W=W^s_\Reg(\gamma_Q)$.
\item\label{br-H3} The pair $(\gamma_P,\gamma_Q)$ is \emph{not} a transfer pair in $\Reg$
\textup{(}Definition~\ref{def:dyn-link}\textup{)}: there are $y_0\in W^s_\Reg(\gamma_P)$
and an open neighbourhood $R$ of $y_0$ in $\Lambda_{F,E}$ with $R\cap W=\varnothing$.
\end{enumerate}

The arcs $\beta_P$, $\beta_Q$ of the end data are compact arcs of the unstable, respectively
stable, curve of a periodic point in the sense of Section~\ref{ss:fx-ends}: compact subarcs
of the embedded arcs $f^{kq}(W^u_B)$, respectively $f^{-kq}(W^s_B)$, where $q$ is the period
and $W^u_B$, $W^s_B$ are local unstable and stable arcs
\textup{(}Section~\ref{ss:ps-gap}\textup{)}.

\begin{theorem}[the barrier]\label{thm:br-barrier}
Assume \ref{br-H1}--\ref{br-H3}. Then there are a closed set $K\subset\fA_{\mathrm f}$ and an
essential invariant circle\/ $\Gamma$, the \emph{barrier}, such that:
\begin{enumerate}[label=\textup{(B\arabic*)},leftmargin=*]
\item\label{br-B1} $f(K)=K$, $C_{\mathrm o}\subset K$, $C_{\mathrm i}\cap K=\varnothing$, and
for every small regular chart with the branch $S$ and every $y$ in its domain,
$S(y)\in K$ implies $y\in K$;
\item\label{br-B2} $\Gamma\subset K$; $\Gamma$ lies in the closed annulus between
$C_{\mathrm i}$ and $C_{\mathrm o}$, it is disjoint from $C_{\mathrm i}$, and in the central
chart it is the graph of a Lipschitz function \textup{(}it may be the central circle\/
$\Gamma_0$\textup{)};
\item\label{br-B3} the rotation number of $f$ on\/ $\Gamma$ is irrational;
\item\label{br-B4} let\/ $\mathfrak V$ be the connected component of the complement of $K$ in
the open annulus between $C_{\mathrm i}$ and\/ $\Gamma$ whose closure contains $C_{\mathrm
i}$, the \emph{allowed region}. Then\/ $\mathfrak V$ contains a collar of\/ $C_{\mathrm i}$,
namely the set of the points of this annulus whose vertical distance from $C_{\mathrm i}$ in
the central chart is less than some $\delta>0$; $\Gamma$ lies in the closure of\/
$\mathfrak V$; and for every $\epsilon>0$ and every finite set\/ $\mathsf E$ of points there
is a simple closed curve in\/ $\mathfrak V$, of class $C^\infty$ in the central chart, not
contractible in\/ $\T\times\R$ \textup{(}a lift to the plane of a parametrization of it
satisfies $c(t+1)=c(t)+(n,0)$ with an integer $n\ne0$\textup{)}, which lies in the set\/
$\{|r-\psi(\theta)|<\epsilon\}$, where\/ $\Gamma=\{r=\psi(\theta)\}$ in the central chart,
and avoids\/ $\mathsf E$.
\end{enumerate}
\end{theorem}

The component\/ $\mathfrak V$ in \ref{br-B4} is well defined and contains such a collar. In
the central chart $C_{\mathrm i}$ is the graph $\{r=u_{\mathrm i}(\theta)\}$ of a $C^1$
function, and\/ $\Gamma$ is a graph which does not meet it, so it lies on one side of it,
where $\sigma_{\mathrm i}(u_{\mathrm i}(\theta)-r)>0$ for a sign $\sigma_{\mathrm i}$, at a
positive distance; $C_{\mathrm i}$ is a compact set disjoint from the closed set $K$. Hence
for small $\delta>0$ the collar $\{0<\sigma_{\mathrm i}(u_{\mathrm i}(\theta)-r)<\delta\}$
lies in the open annulus, is connected and does not meet $K$, so it lies in one component
of the complement of $K$, whose closure contains $C_{\mathrm i}$. Every component whose
closure contains a point of $C_{\mathrm i}$ contains points of the open annulus close to
this point, and these points belong to the collar; so it is this component.

\begin{corollary}[one-sided prohibition]\label{cor:br-prohibition}
In the situation of Theorem~\textup{\ref{thm:br-barrier}}, if $w\in\tilde\fM^\circ\setminus
\Sigma$ and $\pi_+(w)\in\Gamma$, then $\pi_-(w)\in K$; in particular $\pi_-(w)\notin\mathfrak
V$.
\end{corollary}

\begin{proof}
The set $\tilde\fM^\circ\setminus\Sigma$ is open in the surface, and the maps $\pi_\pm$ are
local diffeomorphisms there; so $w$ has a neighbourhood $\mathcal U$ in
$\tilde\fM^\circ\setminus\Sigma$ on which $\pi_-$ and $\pi_+$ are injective and which lies in
one of the sets\/ $\tilde\fM^\circ\cap\{s_1<s<s_1+d\}$, that is, a small regular chart. Its
branch $S$ maps $\pi_-(w)$ to $\pi_+(w)\in\Gamma\subset K$, so $\pi_-(w)\in K$ by
\ref{br-B1}, and $K\cap\mathfrak V=\varnothing$.
\end{proof}

The theorem is proved in Section~\ref{ss:br-proof}. The order of the ends is arbitrary: the
entrance may be at either end, and the proof does not distinguish the two cases, since in
Section~\ref{ss:br-boundary} the central chart is reflected, if necessary, so that the
entrance lies above the central circle.

We use the following facts for the fold chart, which are proved for twist charts in Part~VI
by arguments which do not use the twist.

\begin{lemma}[facts on the fold chart]\label{lem:br-facts}
\begin{enumerate}[label=\textup{(\alph*)},leftmargin=*]
\item If $(a_i,p_i)_{0\le i\le q}$ is a lifted orbit of $f$ in\/ $\Int\fA_{\mathrm f}$ with
$a_q=a_0+M$, $p_q=p_0$, $M\in\Z$, and $q\ge1$ is the smallest integer with this property,
then the image under\/ $\Xi\circ\imath$ of the solution of the restricted system through
$(0,a_0,p_0)$ is a cycle $\gamma$ in $\Reg$, and its multipliers are the two eigenvalues of
the derivative of $f^q$ at $(a_0,p_0)$ and $2(m-1)$ numbers which do not lie on the unit
circle.
\item Lemma~\textup{\ref{lem:ps-asym}} holds for the fold chart and the ring\/
$\fA_{\mathrm f}$, with the periodic orbits and cycles of \textup{(a)}.
\item Lemma~\textup{\ref{lem:ps-curves}} holds for periodic orbits of $f$ in\/
$\Int\fA_{\mathrm f}$ which are hyperbolic as fixed points of the corresponding powers of
$f$, with the stable and unstable curves of Section~\textup{\ref{ss:fx-ends}}: if\/
$\Reg$ satisfies \ref{Pe3}, the intersection of the unstable curve of one such point with
the stable curve of another one, or of the same one, is countable.
\end{enumerate}
\end{lemma}

\begin{proof}
(a) The solution is closed after the time $qd$ and not earlier, and\/ $\Xi\circ\imath$ is
injective; by Lemma~\ref{lem:ring-reduced} its image is a cycle in $\Reg$. The assertion on
the multipliers is the proof of Proposition~\ref{prop:ring-cycles}\,(a), which uses only
\ref{T2r}, \ref{T4r} and Lemma~\ref{lem:ring-reduced}. (b) The proof of
Lemma~\ref{lem:ps-asym} uses \ref{T2r}, the compactness of\/ $\fA^\sharp_{\mathrm f}/T_d$,
the uniform continuity of\/ $\Xi$ and\/ $\imath$ on compact sets and
Lemma~\ref{lem:ring-reduced}; all these are available. It uses moreover
Lemma~\ref{lem:ring-action} to identify the image of the periodic solution with the cycle;
here this identification is \textup{(a)}. (c) In the proof of
Lemma~\ref{lem:ps-curves} the twist is used only to show that the curves lie in the
interior of the ring; here they are defined as subsets of\/ $\Int\fA_{\mathrm f}$, which is
invariant under $f^{\pm1}$. The rest of the proof uses (b), Lemma~\ref{lem:ch-local}\,(b),
the stable manifold theorem, the condition $ds(\Xi^*X)>0$ and \ref{Pe3}, and
Proposition~\ref{prop:ring-cycles}\,(a) for the hyperbolicity of the cycles, which is
replaced by \textup{(a)}: the periodic orbits are hyperbolic as fixed points of the powers
of $f$, and the other multipliers of the cycles do not lie on the unit circle.
\end{proof}

\subsection{Reachable points}\label{ss:br-reach}
Let $\overline W$ be the closure of $W$ in $\Lambda_{F,E}$. Replacing $R$ by $R\cap\Reg$ we
may assume $R\subset\Reg$. A point $z\in\Lambda_{F,E}$ is \emph{reachable} if $z=\phi^t(x)$
with $x\in R$, $t\ge0$, $\phi^\tau(x)$ defined and in $\Reg$ for $0\le\tau\le t$; let\/
$\check R$ be the set of the reachable points. On the chart we use the sets
\[
 \overline W_*=\bigl\{w\in\widehat{\mathcal V}:\ \Xi(w)\in\overline W\bigr\},\qquad
 \check R_*=\bigl\{w\in\widehat{\mathcal V}:\ \Xi(w)\in\check R\bigr\},
\]
where $\Xi(w)$ means the image of the projection of $w$ to $\widetilde{\mathcal V}$. They are
invariant under $T_d$; $\overline W_*$ is closed and\/ $\check R_*$ is open in
$\widehat{\mathcal V}$ by the following lemma.

\begin{lemma}[reachable points]\label{lem:br-reach}
\begin{enumerate}[label=\textup{(\alph*)},leftmargin=*]
\item $\check R$ is open in $\Lambda_{F,E}$, and\/ $\check R\cap\overline W=\varnothing$.
\item Let $x\in\Lambda_{F,E}$ and $t\ge0$ be such that $\phi^\tau(x)$ is defined and lies in
$\Reg$ for $0\le\tau\le t$. Then $x\in\overline W$ if and only if $\phi^t(x)\in\overline W$,
and if $x\in\check R$, then $\phi^t(x)\in\check R$.
\item Let $\tilde z:[s_0,s_1]\to\widehat{\mathcal V}$ be a solution of the system of the
chart. Then $\tilde z(s_0)\in\overline W_*$ if and only if $\tilde z(s_1)\in\overline W_*$,
and $\tilde z(s_0)\in\check R_*$ implies $\tilde z(s_1)\in\check R_*$.
\end{enumerate}
\end{lemma}

\begin{proof}
(a) Let $z=\phi^t(x)\in\check R$. By Lemma~\ref{lem:ch-arc}, applied to $z$ with $J=[-t,0]$
and $O=\Reg$, and to $z$ with $J=\{-t\}$ and $O=R$, there is a neighbourhood\/ $\mathcal Q$
of $z$ such that for $z'\in\mathcal Q$ the points $\phi^{-\tau}(z')$, $0\le\tau\le t$, are
defined and lie in $\Reg$, and $\phi^{-t}(z')\in R$; so $\mathcal Q\subset\check R$. If
$z=\phi^t(x)\in\check R\cap W$, then the forward orbit of $x$ lies in $\Reg$ and tends to
$\gamma_Q$, so $x\in R\cap W$, which is empty. Thus the open set\/ $\check R$ does not meet
$W$, hence does not meet $\overline W$.

(b) Let $x\in\overline W$. By Lemma~\ref{lem:ch-arc} there is a neighbourhood\/ $\mathcal Q$
of $x$ on which $\phi^\tau$, $0\le\tau\le t$, is defined with values in $\Reg$. For
$w\in W\cap\mathcal Q$ the point $\phi^t(w)$ lies in $W$, and $\phi^t(w)\to\phi^t(x)$ as
$w\to x$; so $\phi^t(x)\in\overline W$. Conversely let $\phi^t(x)\in\overline W$. By
Lemma~\ref{lem:ch-arc}, applied to $\phi^t(x)$ with $J=[-t,0]$, there is a neighbourhood\/
$\mathcal Q'$ of $\phi^t(x)$ on which $\phi^{-\tau}$, $0\le\tau\le t$, is defined with
values in $\Reg$. For $w\in W\cap\mathcal Q'$ the forward orbit of $\phi^{-t}(w)$ stays in
$\Reg$ up to $w$ and then follows the orbit of $w$; so $\phi^{-t}(w)\in W$, and
$\phi^{-t}(w)\to x$ as $w\to\phi^t(x)$. The assertion on\/ $\check R$ is the definition.

(c) By Lemma~\ref{lem:ring-reduced}, $\Xi$ maps the solution to an arc of an orbit of
$\phi^t$, described in the direction of the flow, which lies in $\Reg$ because\/ $\Xi$ takes
values in $\Reg$. Apply (b).
\end{proof}

\subsection{Strong stable discs}\label{ss:br-discs}
Let $\mathcal Z_t=\{w\in\widehat{\mathcal V}:s(w)=t\}$ be the slices; $T_d^k$ identifies
$\mathcal Z_t$ with $\mathcal Z_{t+kd}$, and $\Phi^d$ maps (a part of) $\mathcal Z_t$ into
$\mathcal Z_{t+d}$. For $x\in\fA_{\mathrm f}$ and $|\xi|<r_f/C_f$ the solution through
$\mathsf W^s(0,x,\xi)$ is defined for all $s\ge0$, because the base solution
$\varphi_{s,0}(x)$ stays in the ring, and by \ref{T4r}
\begin{equation}\label{eq:br-Theta}
 \Phi^{kd}\bigl(\mathsf W^s(0,x,\xi)\bigr)=\mathsf W^s\bigl(kd,f^k(x),\Theta^{(k)}_x(\xi)
 \bigr),\qquad\bigl|\Theta^{(k)}_x(\xi)\bigr|\le C_f\,|\xi|\,e^{-\mu_fkd}\quad(k\ge0),
\end{equation}
where $\Theta^{(k)}_x(\xi)$ is determined uniquely, since\/ $\mathsf W^s(kd,\cdot)$ is an
embedding. We write $\Theta_x=\Theta^{(1)}_x$. The map $(x,\xi)\mapsto\Theta_x(\xi)$ is of
class $C^1$: the map $(x,\xi)\mapsto\Phi^d(\mathsf W^s(0,x,\xi))$ is of class $C^1$ with
values in the image of the embedding\/ $\mathsf W^s(d,\cdot)$, whose inverse is of class
$C^1$ on this image. By the uniqueness of solutions,
$\Theta^{(k)}_x=\Theta_{f^{k-1}x}\circ\dots\circ\Theta_x$. Let
$L^{(k)}_x=D\Theta^{(k)}_x(0)$, $L_x=L^{(1)}_x$; then
$L^{(k)}_x=L_{f^{k-1}x}\cdots L_x$, and \eqref{eq:br-Theta} gives\/
$\|L^{(k)}_x\|\le C_fe^{-\mu_fkd}$. For $x\in\fA_{\mathrm f}$ and $v\in\R^{m-1}$ put
\[
 |v|_x=\sup_{j\ge0}e^{\mu_fjd/2}\,\bigl|L^{(j)}_xv\bigr| .
\]

\begin{lemma}[adapted discs]\label{lem:br-discs}
\begin{enumerate}[label=\textup{(\alph*)},leftmargin=*]
\item $|\cdot|_x$ is a norm on\/ $\R^{m-1}$, $|v|\le|v|_x\le C_f|v|$, the function
$(x,v)\mapsto|v|_x$ is continuous, and\/ $|L_xv|_{f(x)}\le e^{-\mu_fd/2}|v|_x$.
\item There is $\bar a_0\in(0,r_f/(2C_f))$ such that for $0<a\le\bar a_0$, $x\in\fA_{\mathrm f}$ and\/
$|\xi|_x\le a$ we have\/ $|\Theta_x(\xi)|_{f(x)}\le e^{-\mu_fd/4}|\xi|_x$.
\end{enumerate}
\end{lemma}

\begin{proof}
(a) A supremum of seminorms which is at least $|v|$ (the term $j=0$) is a norm. The terms
satisfy $e^{\mu_fjd/2}|L^{(j)}_xv|\le C_fe^{-\mu_fjd/2}|v|$, which gives the upper bound and
shows that for $|v|\ge\delta>0$ the supremum is attained among finitely many $j$, uniformly
for $x$ in the compact ring and $|v|$ bounded; since every term is continuous in $(x,v)$, so is
the supremum where $v\ne0$, and at $v=0$ continuity follows from the upper bound. Finally
$|L_xv|_{f(x)}=\sup_{j\ge0}e^{\mu_fjd/2}|L^{(j+1)}_xv|\le e^{-\mu_fd/2}|v|_x$.

(b) Write $\Theta_x(\xi)=L_x\xi+\varrho_x(\xi)$. Since $D\Theta$ is uniformly continuous on
the compact set $\fA_{\mathrm f}\times\{|\xi|\le r_f/(2C_f)\}$, there is a function
$\varpi(t)\to0$ ($t\to0$) with $|\varrho_x(\xi)|\le\varpi(|\xi|)|\xi|$. By (a),
$|\Theta_x(\xi)|_{f(x)}\le\bigl(e^{-\mu_fd/2}+C_f\varpi(|\xi|)\bigr)|\xi|_x$, and
$|\xi|\le|\xi|_x\le a$. Choose $\bar a_0$ with $e^{-\mu_fd/2}+C_f\varpi(\bar a_0)\le e^{-\mu_fd/4}$.
\end{proof}

For $x\in\fA_{\mathrm f}$, $0<a\le\bar a_0$ and $t\in d\Z$ let
\[
 D_a(t,x)=\bigl\{\mathsf W^s(t,x,\xi):\ |\xi|_x\le a\bigr\}\subset\mathcal Z_t,\qquad
 D_a(x)=D_a(0,x) .
\]
This is a compact embedded disc of dimension $l=m-1$ in the strong stable fibre of
$\imath(t,x)$, since the unit ball of a norm is a convex body. Its \emph{interior} is the
part with $|\xi|_x<a$; it is dense in the disc. By Lemma~\ref{lem:br-discs}\,(b) and
\eqref{eq:br-Theta},
\begin{equation}\label{eq:br-step}
 \Phi^d\bigl(D_a(t,x)\bigr)\subset\bigl\{\mathsf W^s(t+d,f(x),\xi):\
 |\xi|_{f(x)}\le e^{-\mu_fd/4}a\bigr\}\subset\Int D_a\bigl(t+d,f(x)\bigr).
\end{equation}
The number $a$ is fixed in Section~\ref{ss:br-slope}.

\subsection{The backward inclination lemma}\label{ss:br-slope}
\emph{A chart near the surface.} We use the linear coordinates of the covering of\/
$\mathbb V$ \textup{(}convention (ii) of Section~\ref{ss:ps-setting}\textup{)}; points of the
fibres close to their bases are added and subtracted in these coordinates, the fibres being
lifted continuously from the base. For $c$ in a neighbourhood of\/ $\fA_{\mathrm f}$ in
$\T\times\mathsf P_{\mathrm f}$ and small $\xi,\eta\in\R^{m-1}$ let
\[
 \Upsilon(c,\xi,\eta)=\mathsf W^s(0,c,\xi)+\mathsf W^u(0,c,\eta)-\imath(0,c)\in\mathcal Z_0 .
\]
Then $\Upsilon(c,\xi,0)=\mathsf W^s(0,c,\xi)$ and $\Upsilon(c,0,\eta)=\mathsf W^u(0,c,\eta)$.
For $\rho>0$ let\/ $\mathcal A_\rho$ be the open $\rho$-neighbourhood of\/ $\fA_{\mathrm f}$
and $B_\rho$ the open ball of radius $\rho$ in\/ $\R^{m-1}$.

\begin{lemma}[the chart near the surface]\label{lem:br-chart}
There is $r_1>0$ such that\/ $\Upsilon$ is a $C^2$ diffeomorphism of\/
$\mathcal A_{r_1}\times B_{r_1}\times B_{r_1}$ onto an open neighbourhood of\/
$\imath(0,\fA_{\mathrm f})$ in $\mathcal Z_0$. The image of\/
$\mathcal A_{r_1}\times\{0\}\times B_{r_1}$ is an embedded submanifold of dimension $m+1$,
the \emph{unstable side} $\mathcal U_0$ of the slice, and the image of\/
$\mathcal A_{r_1}\times B_{r_1}\times\{0\}$ is the \emph{stable side}.
\end{lemma}

\begin{proof}
At a point $(c,0,0)$ with $c\in\fA_{\mathrm f}$ the differential of\/ $\Upsilon$ maps the
three factors onto the tangent plane $E^g_c$ of the graph, the tangent space $E^s_c$ of the
stable fibre and the tangent space $E^u_c$ of the unstable fibre at $\imath(0,c)$; the
dimensions add up to $2+2(m-1)=2m=\dim\mathcal Z_0$, and each restriction is injective, since
$\imath$ and the fibres are embeddings. We show that these spaces are independent. Let
$\mathsf T=T_d^{-1}\circ\Phi^d$ on $\mathcal Z_0$. By \ref{T2r}, \eqref{eq:br-Theta} and its
analogue for $\mathsf W^u$ with the time reversed, $D\mathsf T^k$ maps $E^g_c$, $E^s_c$, $E^u_c$
onto $E^g_{f^kc}$, $E^s_{f^kc}$, $E^u_{f^kc}$ for all $k\in\Z$, and since the derivatives of\/
$\mathsf W^{s,u}$ in $\xi$ at $\xi=0$ and their left inverses are bounded on the compact ring,
\[
 |D\mathsf T^kv_s|\le C\,e^{-\mu_fkd}|v_s|,\qquad |D\mathsf T^{-k}v_u|\le C\,e^{-\mu_fkd}|v_u|,
 \qquad |D\mathsf T^{\pm k}v_g|\le C\,e^{\mu_fkd/8}|v_g|
\]
for $v_s\in E^s_c$, $v_u\in E^u_c$, $v_g\in E^g_c$, $k\ge0$; the last bound is the bound
$C_fe^{\frac18\mu_f|s-s_0|}$ of \ref{T4r} for the derivatives of the base solutions, together
with the boundedness of $D\imath$ and of a left inverse of it. If $v_g+v_s+v_u=0$, then
$|v_u|\le Ce^{-\mu_fkd}|D\mathsf T^kv_u|\le C^2e^{-\mu_fkd}(e^{\mu_fkd/8}|v_g|+|v_s|)$ for all
$k$, so $v_u=0$; in the same way, with $\mathsf T^{-k}$, $v_s=0$; then $v_g=0$. Hence\/
$\Upsilon$ is a local diffeomorphism near the compact set\/ $\fA_{\mathrm f}\times\{0\}\times
\{0\}$, on which it is injective. A local homeomorphism which is injective on a compact set
is injective on a neighbourhood of it: otherwise there are $p_k\ne p_k'$ with the same image
converging to points $p,p'$ of the compact set with the same image, so $p=p'$, and the
injectivity near $p$ fails. The maps\/ $\mathsf W^{s,u}$ and\/ $\imath$ are of class $C^2$,
hence so is\/ $\Upsilon$, and its inverse by the inverse function theorem.
\end{proof}

We write points of the box as $(c,\xi,\eta)$ and $w=(c,\eta)$, with the norm
$\max(|c-c'|,|\eta|)$ for differences, $c$ being lifted to the plane.

\begin{lemma}[backward inclination]\label{lem:br-slope}
There are an integer $q\ge1$ and numbers $r\in(0,r_1)$, $\bar a_1\in(0,\bar a_0]$ with the following
property, where $g=f^{-q}$ and $0<a\le\bar a_1$. Let $x\in\fA_{\mathrm f}$, $|\eta_0|<r/2$,
$\zeta_0=\mathsf W^u(0,x,\eta_0)$, and let $\Delta\subset\mathcal Z_0\cap\overline W_*$ be an
embedded disc of class $C^1$ and of dimension $l=m-1$ through $\zeta_0$ with
$T_{\zeta_0}\Delta\oplus T_{\zeta_0}\mathcal U_0=T_{\zeta_0}\mathcal Z_0$. If
$g^{n_j}(x)\to z$ for a sequence $n_j\to\infty$, then $D_a(z)\subset\overline W_*$.
\end{lemma}

\begin{proof}
\emph{The map.} Let $\mathsf T=T_d^{-1}\circ\Phi^d$ as above. For $q\ge1$ and $\rho\le r_1$
small, $\mathsf T^{-q}$ is defined on\/ $\Upsilon(\overline{\mathcal A_\rho}\times
\overline B_\rho\times\overline B_\rho)$, the solutions of the system of the chart from these
points are defined in $\widehat{\mathcal V}$ on the time interval $[-qd,0]$, and
\[
 \hat G=\Upsilon^{-1}\circ\mathsf T^{-q}\circ\Upsilon=(c',\xi',\eta')
\]
is of class $C^2$ there, with values in\/ $\mathcal A_{r_1}\times B_{r_1}\times B_{r_1}$;
this holds at the points $(c,0,0)$, $c\in\fA_{\mathrm f}$, because $\fA_{\mathrm f}$ is
invariant, and then near them by compactness. By \ref{T2r} and \ref{T4r} for\/ $\mathsf W^u$
with the time reversed,
\begin{equation}\label{eq:br-G1}
 \hat G(c,0,\eta)=\bigl(g(c),0,\eta'(c,0,\eta)\bigr),\qquad|\eta'(c,0,\eta)|\le
 C_fe^{-\mu_fqd}|\eta| .
\end{equation}
The fibre map $\Theta^{(q)}_{c'}$ has the invertible derivative $L^{(q)}_{c'}$ at $0$, since
$D\mathsf T^q$ maps the tangent space of the stable fibre of $c'$ injectively into that of
$f^q(c')$; so, after decreasing $\rho$, for\/ $|\xi|<\rho$ there is a unique small $\xi'$
with $\mathsf T^q\mathsf W^s(0,g(c),\xi')=\mathsf W^s(0,c,\xi)$, that is,
\begin{equation}\label{eq:br-G2}
 \hat G(c,\xi,0)=\bigl(g(c),\xi'(c,\xi,0),0\bigr),\qquad A(c):=D_\xi\xi'(c,0,0)=
 \bigl(L^{(q)}_{g(c)}\bigr)^{-1} .
\end{equation}

\emph{The choice of $q$.} For $c\in\fA_{\mathrm f}$ we have $\|A(c)^{-1}\|\le
C_fe^{-\mu_fqd}$ by \eqref{eq:br-Theta}, $\|D_\eta\eta'(c,0,0)\|\le C_fe^{-\mu_fqd}$ by
\eqref{eq:br-G1}, and\/ $\|Dg(c)\|\le C_3e^{\mu_fqd/8}$ by the bound of \ref{T4r} for the
derivatives of the base solutions, with a constant $C_3$ which depends on the bounds of
$D\imath$ and of a left inverse. We fix $q$ so large that
\[
 C_fe^{-\mu_fqd}\le\tfrac14,\qquad C_f^{-1}e^{\mu_fqd}\ge16\max\bigl(1,C_3e^{\mu_fqd/8}\bigr);
\]
this is possible since $\frac18<1$. Thus the rates used are $\mu_f$ for the fibre
coordinates and $\frac18\mu_f$ for the growth along the graph; the bound with the exponent
$\frac34\mu_f$ in \ref{T4r} is not needed.

\emph{Estimates on a box.} By \eqref{eq:br-G1} and \eqref{eq:br-G2}, at the points with
$\eta=0$ the derivatives $D_\xi c'$, $D_\xi\eta'$ vanish, and at the points with $\xi=0$ the
derivatives $D_c\xi'$, $D_\eta\xi'$ vanish. Let $C_2$ be a bound for the second derivatives
of\/ $\hat G$ and for the Lipschitz constant of $A$ on the box\/
$\mathsf B_\rho=\overline{\mathcal A_\rho}\times\overline B_\rho\times\overline B_\rho$; it
remains such a bound if\/ $\rho$ is decreased. Let
$b_0=\sup_{c\in\overline{\mathcal A_\rho}}\max(\|Dg(c)\|,\|D_\eta\eta'(c,0,0)\|)$,
$b_1=\sup_{c\in\overline{\mathcal A_\rho}}\|D_\eta\eta'(c,0,0)\|$ and
$b_*=\inf_{c\in\overline{\mathcal A_\rho}}\|A(c)^{-1}\|^{-1}$. By the choice of $q$ and by
continuity, after decreasing $\rho$ we have $b_*\ge8\max(1,b_0)$ and $b_1\le\frac38$.
Integrating along segments we get, for every $r\le\rho$, on the box\/
$\mathsf B_r=\overline{\mathcal A_r}\times\overline B_r\times\overline B_r$
\begin{equation}\label{eq:br-box}
\begin{gathered}
 |\eta'|\le\bigl(\tfrac38+2C_2r\bigr)|\eta|,\qquad
 \|D_\xi w'\|\le C_2|\eta|,\qquad\|D_w\xi'\|\le C_2|\xi|,\\
 \|D_\xi\xi'-A(c)\|\le C_2(|\xi|+|\eta|),\qquad\|D_ww'\|\le b_0+C_2(|\xi|+|\eta|).
\end{gathered}
\end{equation}
Indeed $\eta'$ vanishes at the points with $\eta=0$, and\/
$\|D_\eta\eta'(c,\xi,\eta)\|\le b_1+C_2(|\xi|+|\eta|)$; the other inequalities are obtained
in the same way from the values at the points with $\eta=0$, with $\xi=0$, and at the
points $(c,0,0)$, where $D_ww'$ is the block matrix with the blocks $Dg(c)$ and
$D_\eta\eta'(c,0,0)$. We fix $r\le\rho$ so small that
\[
 \tfrac38+2C_2r\le\tfrac12,\qquad B:=b_*-4C_2r\ge4\max(1,b_0+2C_2r),\qquad C_2r\le\tfrac14B,
\]
and put $\bar a_1=\min(\bar a_0,r/2)$.

\emph{The first steps.} Let $\hat\Delta=\Upsilon^{-1}(\Delta)$ near $\hat\zeta_0=(x,0,\eta_0)$.
The marked points $\hat G^k(\hat\zeta_0)=(c_k,0,\eta_k)$ have $c_k=g^k(x)\in\fA_{\mathrm f}$
and $|\eta_k|\le4^{-k}|\eta_0|<r/2$, by \eqref{eq:br-G1} and the choice of $q$. The tangent
space of $\hat\Delta$ at
$\hat\zeta_0$ is complementary to $\{\xi=0\}$, so it is the graph $\{(\mathcal L_0v,v)\}$ of a
linear map $\mathcal L_0$ from the space of $\xi$ to that of $w$. At a marked point $D_w\xi'=0$,
so the image of the graph of $\mathcal L_k$ under $D\hat G$ is the graph of
\[
 \mathcal L_{k+1}=\bigl(D_\xi w'+D_ww'\,\mathcal L_k\bigr)\bigl(D_\xi\xi'\bigr)^{-1},\qquad
 \|\mathcal L_{k+1}\|\le\frac{(b_0+C_2|\eta_k|)\|\mathcal L_k\|+C_2|\eta_k|}{b_*-C_2|\eta_k|}
 \le\tfrac14\|\mathcal L_k\|+\tfrac14 ,
\]
by \eqref{eq:br-box} and the choice of $r$, since\/ $|\eta_k|<r/2$. Hence $\|\mathcal L_{k_1}\|\le\frac12$ for some $k_1$. Choose a
neighbourhood\/ $\hat\Delta^0$ of $\hat\zeta_0$ in $\hat\Delta$ with
$\hat G^k(\hat\Delta^0)\subset\Int\mathsf B_r$ for $k\le k_1$. Then $\hat G^{k_1}(\hat\Delta^0)$
is an embedded $C^1$ disc through $(c_{k_1},0,\eta_{k_1})$ whose tangent space there is the
graph of $\mathcal L_{k_1}$; by the inverse function theorem it contains the graph of a $C^1$
map $H_0$ from a ball $\{|\xi|<t_0\}$ to the space of $w$ with $H_0(0)=(c_{k_1},\eta_{k_1})$,
and, decreasing $t_0\le r$, $\|DH_0\|\le1$ and the graph lies in\/ $\mathsf B_r$.

\emph{Growth.} Suppose that $H_k$ is a $C^1$ map on $\{|\xi|<t_k\}$, $t_k\le r$, whose graph
lies in\/ $\mathsf B_r$ and in $\hat G^{k_1+k}(\hat\Delta^0)$, with
$H_k(0)=(c_{k_1+k},\eta_{k_1+k})$ and $M_k=\sup\|DH_k\|\le1$; let $S_k$ be the supremum of
$|\eta|$ on the graph. Put $\phi(\xi)=\xi'(H_k(\xi),\xi)$ and $c_*=c_{k_1+k}$. Then
$\phi(0)=0$, and on the graph $|c-c_*|\le M_k|\xi|\le r$, so by \eqref{eq:br-box}
\[
 \|D\phi(\xi)-A(c_*)\|\le C_2(|\xi|+|\eta|)+C_2|c-c_*|+C_2|\xi|M_k\le4C_2r .
\]
Let $A=A(c_*)$, so that $\|A^{-1}\|\le1/b_*$. For\/ $|v|<Bt_k$ the map
$\xi\mapsto A^{-1}(v-\phi(\xi)+A\xi)$ maps the closed ball $\{|\xi|\le t_k'\}$, $t_k'<t_k$ with
$|v|\le Bt_k'$, into itself, since its value has the norm at most
$(Bt_k'+4C_2rt_k')/b_*=t_k'$, and it is a contraction with the constant $4C_2r/b_*<1$. So
$\phi$ is injective on the ball\/ $\{|\xi|<t_k\}$ \textup{(}because\/
$|\phi(\xi_1)-\phi(\xi_2)|\ge B|\xi_1-\xi_2|$\textup{)}, its image contains the ball\/
$\{|v|<Bt_k\}$, and $\phi$ has a $C^1$ inverse there. Let $t_{k+1}=\min(r,Bt_k)$ and
$H_{k+1}(v)=w'\bigl(H_k(\phi^{-1}v),\phi^{-1}v\bigr)$ for\/ $|v|<t_{k+1}$. Its graph is
contained in $\hat G(\operatorname{graph}H_k)$, it passes through the next marked point, and
$S_{k+1}\le\frac12S_k$ by \eqref{eq:br-box}. Its derivative is
$(D_\xi w'+D_ww'DH_k)(D\phi)^{-1}$, hence
\[
 M_{k+1}\le\frac{(b_0+2C_2r)M_k+C_2S_k}{B}\le\tfrac14M_k+\frac{C_2S_k}B\le1 .
\]
The points of the graph of $H_{k+1}$ have $|\xi|<r$, $|\eta|\le S_{k+1}\le r$ and
$|c-c_{k_1+k+1}|\le M_{k+1}|v|<r$, so the graph lies in\/ $\mathsf B_r$. By induction all
$H_k$ exist; $t_k=r$ for large $k$ because $B>1$; $S_k\le2^{-k}r$, and therefore
$M_k\to0$.

\emph{The limit.} For large $j$ let $k=n_j-k_1$. For\/ $|\xi|<r$,
$|H_k(\xi)-(c_{n_j},0)|\le M_kr+S_k\to0$, and $c_{n_j}=g^{n_j}(x)\to z$. Hence the points
$\Upsilon(H_k(\xi),\xi)$ converge to\/ $\Upsilon(z,\xi,0)=\mathsf W^s(0,z,\xi)$. These points
lie in $\mathsf T^{-q(k_1+k)}(\Delta)$, which is contained in $\overline W_*$ by
Lemma~\ref{lem:br-reach}\,(c), because the solutions between the successive images are
defined in $\widehat{\mathcal V}$ by the choice of the box. Since $\overline W_*$ is closed,
$\mathsf W^s(0,z,\xi)\in\overline W_*$ for\/ $|\xi|<r$. Finally $|\xi|\le|\xi|_z\le a<r$ on
$D_a(z)$.
\end{proof}

From now on $q$ and $r$ are those of Lemma~\ref{lem:br-slope}, $g=f^{-q}$, and the radius
$a\in(0,\bar a_1]$ of the discs is fixed.

\subsection{The support and the branches}\label{ss:br-support}
Let
\[
 \mathsf H=\bigl\{x\in\fA_{\mathrm f}:\ D_a(x)\subset\overline W_*\bigr\},\qquad
 K=\operatorname{supp}\bigl(\mu|_{\mathsf H}\bigr) .
\]
Thus $x\in K$ if and only if\/ $\mu(\mathcal O\cap \mathsf H)>0$ for every neighbourhood\/ $\mathcal
O$ of $x$ in\/ $\fA_{\mathrm f}$. Since\/ $\fA_{\mathrm f}$ is a compact metric space,
$\mu(\mathsf H\setminus K)=0$.

Before the main lemma we relate the strong fibres in the slices to the sides of the passage
near a meeting. For $w\in\tilde\fM^\circ$ let $\tilde z_w$ be the solution through $w$; it is
defined for all times, and by Section~\ref{ss:fx-passage} and the proof of
Lemma~\ref{lem:ps-bases}\,(b), for $k\in\Z$ with $kd\le s(w)-\tau_{\max}$, respectively
$kd\ge s(w)+\tau_{\max}$,
\begin{equation}\label{eq:br-tails}
 \tilde z_w(kd)=\mathsf W^u\bigl(kd,f^k(\pi_-(w)),\eta_k\bigr),\qquad\text{respectively}\qquad
 \tilde z_w(kd)=\mathsf W^s\bigl(kd,f^k(\pi_+(w)),\xi_k\bigr),
\end{equation}
with\/ $|\eta_k|\to0$ as $k\to-\infty$ and\/ $|\xi_k|\to0$ as $k\to+\infty$. Near $w$ the
flow is transversal to\/ $\hat{\mathcal S}$, so by the inverse function theorem the map
$(t,\sigma)\mapsto\Phi^t(\sigma)$, $\sigma\in\hat{\mathcal S}$ near $w$, $|t|$ small, is a
$C^1$ diffeomorphism onto a neighbourhood of $w$, and we let $\mathrm{pr}$ be the projection
of this neighbourhood to\/ $\hat{\mathcal S}$ along the flow.

\begin{lemma}[fibres and sides near a meeting]\label{lem:br-transport}
Let $w\in\tilde\fM^\circ$, let $k_-<k_+$ be integers with $k_-d<s(w)-\tau_{\max}$,
$k_+d>s(w)+\tau_{\max}$ and\/ $|\eta_{k_-}|<r_1/2$, $|\xi_{k_+}|<r_1/2$ in
\eqref{eq:br-tails}, and put $\zeta_\pm=\tilde z_w(k_\pm d)$. There are neighbourhoods
$N_\pm$ of $\zeta_\pm$ in $\mathcal Z_{k_\pm d}$ and a neighbourhood $O$ of $w$ in\/
$\hat{\mathcal S}$ such that $P_\pm=\mathrm{pr}\circ\Phi^{s(w)-k_\pm d}$ are $C^1$
diffeomorphisms of $N_\pm$ onto $O$, $P_-=P_+\circ\Phi^{(k_+-k_-)d}$ on $N_-$, and:
\begin{enumerate}[label=\textup{(\alph*)},leftmargin=*]
\item $P_-$ maps the part of $T_d^{k_-}(\mathcal U_0)$ in $N_-$ onto\/
$\hat{\mathcal W}^-\cap O$, and $P_+$ maps the part of the stable side $T_d^{k_+}\Upsilon(\mathcal
A_{r_1}\times B_{r_1}\times\{0\})$ in $N_+$ onto\/ $\hat{\mathcal W}^+\cap O$;
\item $P_+$ maps the part in $N_+$ of the strong stable fibre\/
$\mathsf W^s(k_+d,f^{k_+}(\pi_+(w)),\cdot)$ into the fibre\/ $\mathfrak f_+(w)$, and $P_-$
maps the part in $N_-$ of\/ $\mathsf W^u(k_-d,f^{k_-}(\pi_-(w)),\cdot)$ into $\mathfrak f_-(w)$;
\item if $w\notin\Sigma$, then for every embedded $C^1$ disc $F\subset N_+$ of dimension $l$
through $\zeta_+$ contained in the strong stable fibre of (b), the disc
$\Phi^{-(k_+-k_-)d}(F)$ is transversal at $\zeta_-$ to $T_d^{k_-}(\mathcal U_0)$ in
$\mathcal Z_{k_-d}$; and for every such disc $F'\subset N_-$ in the strong unstable fibre of
(b) through $\zeta_-$, the disc $\Phi^{(k_+-k_-)d}(F')$ is transversal at $\zeta_+$ to the
stable side in $\mathcal Z_{k_+d}$.
\end{enumerate}
\end{lemma}

The lemma and its use in the proof of Lemma~\ref{lem:br-support}\,(c), together with
Lemma~\ref{lem:br-slope}, are illustrated in Figure~\ref{fig:disc-transport}.

\input{figures/fig-disc-transport}

\begin{proof}
The slices and\/ $\hat{\mathcal S}$ are transversal to the flow and of dimension $2m$; the
flow maps slices to slices; so $P_\pm$ are local diffeomorphisms at $\zeta_\pm$, and
$P_-=P_+\circ\Phi^{(k_+-k_-)d}$ near $\zeta_-$, since both points lie on one solution in the
flow box of $w$. We may take $N_\pm$ with $P_\pm(N_\pm)=O$.

(a) Let $w'\in\hat{\mathcal W}^-$ be close to $w$. Then $w'\in\hat{\mathcal W}^-_\circ$, which
is open, and by \eqref{eq:br-tails} for $w'$ (the proof of Lemma~\ref{lem:ps-bases}\,(b)
applies to every point of\/ $\hat{\mathcal W}^-_\circ$ with $k_-d\le s(w')-\tau_{\max}$, and
this inequality holds for $w'$ close to $w$, because the inequality for $w$ is strict),
$\tilde z_{w'}(k_-d)$ lies on the strong unstable fibre of the point $f^{k_-}(\pi_-(w'))$; by
the continuous dependence of the solutions on the initial point and because $\mathsf W^u$ is
an embedding, its base and its fibre coordinate are close to those of $\zeta_-$. So
$\tilde z_{w'}(k_-d)\in T_d^{k_-}(\mathcal U_0)\cap N_-$ and $w'=P_-(\tilde z_{w'}(k_-d))$.
Thus\/ $\hat{\mathcal W}^-\cap O'\subset M_-:=P_-(T_d^{k_-}(\mathcal U_0)\cap N_-)$ for a
neighbourhood $O'$ of $w$. Both sets are embedded manifolds of dimension $m+1$, so by the
invariance of domain the first is open in the second, and there is an open set $O\subset O'$
with $M_-\cap O=\hat{\mathcal W}^-\cap O$; we decrease $N_\pm$ accordingly. The same argument
applies to the sign $+$.

(b) By (a) the image of a point of the fibre lies in\/ $\hat{\mathcal W}^+$. Its solution
lies, at the time $k_+d$, on the strong stable fibre of the point
$\imath(k_+d,f^{k_+}(\pi_+(w)))$; by the uniqueness in the converse part of \ref{T4r} its
base solution is that of $w$, so its label read at the index $0$ is $\pi_+(w)$, and it lies
in\/ $\mathfrak f_+(w)$. The same for the sign $-$.

(c) By Lemma~\ref{lem:fx-surface}\,(c), $T_w\hat{\mathcal S}=T_w\mathfrak f_+(w)\oplus
T_w\hat{\mathcal W}^-$. The map $P_-^{-1}=\Phi^{-(k_+-k_-)d}\circ P_+^{-1}$ is a
diffeomorphism of $O$ onto $N_-$ which maps\/ $\hat{\mathcal W}^-\cap O$ onto the unstable
side in $N_-$ by (a), and maps $P_+(F)$, which is an open part of\/ $\mathfrak f_+(w)$ by (b)
and since both are $l$-dimensional, onto $\Phi^{-(k_+-k_-)d}(F)$. Hence the tangent spaces at
$\zeta_-$ are complementary. The second assertion is the same with the other decomposition of
Lemma~\ref{lem:fx-surface}\,(c).
\end{proof}

\begin{lemma}[recurrence]\label{lem:br-recurrence}
For $\mu$-almost every $y\in\fA_{\mathrm f}$ there is a sequence $n_j\to\infty$ with
$g^{n_j}(y)\to y$.
\end{lemma}

\begin{proof}
This is Poincar\'e's recurrence theorem \cite[Theorem~1.4]{Walters82}; we give the short
proof. The map $g$ is a homeomorphism of\/ $\fA_{\mathrm f}$ which preserves the finite
measure $\mu$. Let $(\mathcal O_i)$ be a countable basis of the topology of\/
$\fA_{\mathrm f}$, and let $Z_i$ be the set of the points of\/ $\mathcal O_i$ which never
return to\/ $\mathcal O_i$ under $g^n$, $n\ge1$. The sets $g^{-n}(Z_i)$, $n\ge0$, are pairwise
disjoint: if $x\in g^{-n}(Z_i)\cap g^{-n-k}(Z_i)$, $k\ge1$, then $g^n(x)\in Z_i$ and
$g^k(g^nx)\in Z_i\subset\mathcal O_i$. They have equal measure, and the total measure is
finite; so $\mu(Z_i)=0$. A point of\/ $\mathcal O_i$ which returns to\/ $\mathcal O_i$ only
finitely often lies in $g^{-k}(Z_i)$, where $k$ is the time of its last visit. Outside the
null set $\bigcup_i\bigcup_{k\ge0}g^{-k}(Z_i)$ every point returns infinitely often to every
basic set which contains it, which gives the sequence.
\end{proof}

\begin{lemma}[the support]\label{lem:br-support}
\begin{enumerate}[label=\textup{(\alph*)},leftmargin=*]
\item $\mathsf H$ is closed and $f^{-1}(\mathsf H)\subset \mathsf H$.
\item $f(K)=K$ and $K\subset \mathsf H$.
\item Let\/ $\mathcal U$ be a small regular chart with the branch $S$, and let $y\in\pi_-(\mathcal
U)$. If $f^k(S(y))\in \mathsf H$ for infinitely many $k\ge0$ and $g^{n_j}(y)\to y$ for a sequence
$n_j\to\infty$, then $y\in \mathsf H$.
\item For every small regular chart with the branch $S$ and every $y$ in its domain, $S(y)\in
K$ implies $y\in K$.
\end{enumerate}
\end{lemma}

\begin{proof}
(a) Let $x_k\in \mathsf H$, $x_k\to x$. A point $\mathsf W^s(0,x,\xi)$ with $|\xi|_x<a$ is the limit
of the points\/ $\mathsf W^s(0,x_k,\xi)$, which belong to $D_a(x_k)\subset\overline W_*$ for
large $k$ by the continuity of the norm. So the interior of $D_a(x)$ lies in the closed set
$\overline W_*$, and so does its closure $D_a(x)$. Let $f(x)\in \mathsf H$. By \eqref{eq:br-step} the
solutions from the points of $D_a(x)$ reach $D_a(d,f(x))=T_d(D_a(f(x)))\subset\overline W_*$
at the time $d$; by Lemma~\ref{lem:br-reach}\,(c), $D_a(x)\subset\overline W_*$.

(b) By (a), $\mathsf H\subset f(\mathsf H)$, and $\mu(f(\mathsf H))=\mu(\mathsf H)$, so $\mu(f(\mathsf H)\setminus \mathsf H)=0$. Let
$\nu=\mu|_{\mathsf H}$. For a Borel set $Y$, $\nu(f^{-1}Y)=\mu(\mathsf H\cap f^{-1}Y)=\mu(f(\mathsf H)\cap Y)=\nu(Y)$.
Thus $f_*\nu=\nu$, and since $f$ is a homeomorphism of\/ $\fA_{\mathrm f}$,
$f(\operatorname{supp}\nu)=\operatorname{supp}f_*\nu$, i.e. $f(K)=K$. The support of $\nu$ lies
in the closed set $\mathsf H$.

(c) Let $w=(\pi_-|_{\mathcal U})^{-1}(y)$ and $x=S(y)=\pi_+(w)$. By \eqref{eq:br-tails} and the
hypothesis there is $k_+$ with $f^{k_+}(x)\in \mathsf H$, $k_+d>s(w)+\tau_{\max}$ and
$|\xi_{k_+}|_{f^{k_+}x}<a$, $|\xi_{k_+}|<r_1/2$. Then $\zeta_+=\tilde z_w(k_+d)$ lies in the
interior of $D_a(k_+d,f^{k_+}(x))\subset\overline W_*$. Choose $k_-=-qm'$ with $m'\ge1$ so large
that $k_-d<s(w)-\tau_{\max}$ and\/ $|\eta_{k_-}|<r/2$. Let $N_\pm$ be as in
Lemma~\ref{lem:br-transport}, and let $F\subset N_+$ be a small open part of
$D_a(k_+d,f^{k_+}(x))$ around $\zeta_+$, so small that\/ $\Phi^{-(k_+-k_-)d}$ is defined on it
with values in $N_-$. The disc $\Delta=T_d^{-k_-}\Phi^{-(k_+-k_-)d}(F)\subset\mathcal Z_0$ lies
in $\overline W_*$ by Lemma~\ref{lem:br-reach}\,(c) and the $T_d$-invariance of\/
$\overline W_*$; it passes through $T_d^{-k_-}\zeta_-=\mathsf W^u(0,f^{k_-}(y),\eta_{k_-})$,
and it is transversal there to\/ $\mathcal U_0$ by Lemma~\ref{lem:br-transport}\,(c), since
$w\notin\Sigma$. We apply Lemma~\ref{lem:br-slope} with the point $f^{k_-}(y)=g^{m'}(y)$:
$g^{n_j-m'}(g^{m'}y)=g^{n_j}(y)\to y$. Hence $D_a(y)\subset\overline W_*$.

(d) Let $S$ be the branch of a small regular chart\/ $\mathcal U$, $S(y)\in K$, and let\/
$\mathcal O\subset\pi_-(\mathcal U)$ be an open neighbourhood of $y$. Then $S(\mathcal O)$ is an
open neighbourhood of $S(y)$ in\/ $\Int\fA_{\mathrm f}$, so
$\mu(S(\mathcal O)\cap K)=\mu(S(\mathcal O)\cap \mathsf H)>0$. Since $S$ preserves the area, the set
$Y=S^{-1}(S(\mathcal O)\cap K)\subset\mathcal O$ has a positive measure, and by
Lemma~\ref{lem:br-recurrence} almost every $y'\in Y$ satisfies $g^{n_j}(y')\to y'$ for a
sequence $n_j\to\infty$. For such $y'$, $f^k(S(y'))\in K\subset \mathsf H$ for all $k\ge0$ by (b); so
$y'\in \mathsf H$ by (c). Hence $\mu(\mathcal O\cap \mathsf H)\ge\mu(Y)>0$. As $\mathcal O$ is arbitrary,
$y\in K$.
\end{proof}

The passage to the support removes the need to know that the point $y$ itself is recurrent,
and the conclusion holds for every branch, although there are uncountably many of them.

\subsection{The two ends}\label{ss:br-ends}

\begin{lemma}[the ends are separated]\label{lem:br-ends}
$C_{\mathrm o}\subset K$ and $C_{\mathrm i}\cap K=\varnothing$.
\end{lemma}

\begin{proof}
\emph{The exit.} Let $\mathfrak o_Q$ be the periodic orbit of $\gamma_Q$, $q_Q$ its period,
and let $\beta_Q$ lie in the stable curve of $\zeta_Q\in\mathfrak o_Q$; $\gamma_Q$ is the cycle
of $\mathfrak o_Q$ in the sense of Lemma~\ref{lem:br-facts}\,(a). Let $x'$ be a point of the
stable curve of a point of\/ $\mathfrak o_Q$. Every point $\mathsf W^s(0,x',\xi)$,
$|\xi|<r_f/C_f$, has a solution which is defined for all $s\ge0$ in\/ $\widehat{\mathcal V}$,
lies in a compact set, and approaches the solution $\imath(s,\varphi_{s,0}(x'))$, whose values
at the times $kd$ approach the orbit of\/ $\mathfrak o_Q$; by
Lemma~\ref{lem:br-facts}\,(b) its image under\/ $\Xi$ lies in $W$. Hence $D_a(x')\subset
\overline W_*$, and since $f^k(x')$ lies on the stable curve of a point of\/ $\mathfrak o_Q$
for every $k\ge0$, $f^k(x')\in \mathsf H$ for all $k\ge0$.

Let $t\in\mathsf D^{\varepsilon_{\mathrm o}}$ with\/ $|t-t_{\mathrm o}|<\delta_{\mathrm o}$, and
let\/ $\Gamma_t=\Gamma^{\varepsilon_{\mathrm o}}_t$. By Definition~\ref{def:fx-ends} the
connected arc $S_{\mathrm o}^{-1}(\beta_Q)$ has its end points in different components of the
complement of\/ $\Gamma_t$, so it contains a point $y\in\Gamma_t$; then $x'=S_{\mathrm o}(y)\in
\beta_Q$. The map $f$ on\/ $\Gamma_t$ is conjugate to an irrational rotation, hence so is
$g$, and $g^{n_j}(y)\to y$ for a sequence $n_j\to\infty$. By Lemma~\ref{lem:br-support}\,(c),
$y\in \mathsf H$; by Lemma~\ref{lem:br-support}\,(a), $f^{-k}(y)\in \mathsf H$ for all $k\ge0$; the backward
orbit of $y$ is dense in\/ $\Gamma_t$ \textup{(}Lemma~\ref{lem:wd-minimal}\,(b)\textup{)} and
$\mathsf H$ is closed, so\/ $\Gamma_t\subset \mathsf H$.

Let $x_0\in C_{\mathrm o}$ and let\/ $\mathcal O$ be a neighbourhood of $x_0$. By
\eqref{eq:fx-family} and the continuity of the function of\/ $C_{\mathrm o}$, there are
$\delta\in(0,\delta_{\mathrm o})$ and an open interval $I$ of angles such that the arcs over
$I$ of all the circles\/ $\Gamma_t$, $t\in\mathsf D^{\varepsilon_{\mathrm o}}$,
$|t-t_{\mathrm o}|<\delta$, lie in\/ $\mathcal O$. Since $t_{\mathrm o}$ is a point of density of\/
$\mathsf D^{\varepsilon_{\mathrm o}}$, the compact set\/
$\mathsf D^{\varepsilon_{\mathrm o}}\cap[t_{\mathrm o}-\frac12\delta,t_{\mathrm o}+\frac12\delta]$
has a positive measure, and the union of the arcs over $I$ of the circles with parameters in
this set has a positive area (Section~\ref{ss:fx-flat}). It lies in $\mathsf H$. Hence
$\mu(\mathcal O\cap \mathsf H)>0$ and $x_0\in K$.

\emph{The entrance: the anchor.} Let\/ $\mathfrak o_P$ be the periodic orbit of $\gamma_P$, of
period $q_P$, and let $\beta_P$ be a compact $C^1$ arc of the unstable curve of
$\zeta_P\in\mathfrak o_P$, with a regular $C^1$ parametrization $\beta(\vartheta)$,
$\vartheta\in[0,1]$. The end points of $S_{\mathrm i}(\beta_P)$ lie in different components of
the complement of $C_{\mathrm i}$; these components are open, so we may replace $\beta_P$ by
a slightly shorter subarc, and assume that $\beta$ extends to a regular $C^1$ parametrization
of an arc of the unstable curve on $(-\delta_\beta,1+\delta_\beta)$ in the domain\/
$\mathcal D_{\mathrm i}$ of $S_{\mathrm i}$. By the definition of a compact arc there is $K_\beta$
with $f^{-K_\beta q_P}(\beta_P)\subset W^u_B$, a local unstable arc of $\zeta_P$ for $f^{q_P}$,
on which\/ $|f^{-jq_P}(y)-\zeta_P|\le C\nu^j|y-\zeta_P|$, $\nu<1$
\textup{(}Section~\ref{ss:ps-gap}\textup{)}.

The point $z_P=\imath(0,\zeta_P)\in\mathcal Z_0$ is a fixed point of\/ $\mathsf T^{q_P}$, and
$\gamma_P$ is a hyperbolic cycle, so by Lemma~\ref{lem:br-facts}\,(a) $z_P$ is a hyperbolic
fixed point of\/ $\mathsf T^{q_P}$ with stable and unstable subspaces of dimension $m$. The
set\/ $\Xi(\mathcal Z_0)$ is a local section of the flow near $\Xi(z_P)$, and on a small
neighbourhood of $\Xi(z_P)$ in it the first return map along $\gamma_P$ is\/
$\Xi\mathsf T^{q_P}\Xi^{-1}$ (both send a point to the point of its orbit in the section at a
time close to the period of $\gamma_P$, and this point is unique by \ref{chD1}). We fix the
data of Lemma~\ref{lem:ch-data} for $\gamma_P$ with a small neighbourhood of\/ $\Xi(z_P)$ in
this section, and write them in the chart: the box coordinates\/ $\Psi_P$ of
Lemma~\ref{lem:ch-box} for\/ $\mathsf T^{q_P}$ at $z_P$, the radius $r_P$, the sets
$W^s_{\mathrm{loc}}(z_P)$, $W^u_{\mathrm{loc}}(z_P)$ and $N_P=\Psi_P(\mathring Q_{r_P})$.

\emph{Reachable discs.} By Lemma~\ref{lem:ch-local}\,(b) there is $t_y\ge0$ with
$\phi^{t_y}(y_0)\in\Xi(W^s_{\mathrm{loc}}(z_P))$, and by Lemma~\ref{lem:ch-arc} there is an
open neighbourhood\/ $\mathcal V_1\subset R$ of $y_0$ with $\phi^t(\mathcal V_1)\subset\Reg$ for
$0\le t\le t_y$; the open set $\phi^{t_y}(\mathcal V_1)$ consists of reachable points. As in
Step~1 of the proof of Proposition~\ref{prop:ch-link} it contains the image under\/ $\Xi$ of
an embedded disc $\Delta_P\subset\mathcal Z_0$ of dimension $m$, transversal to
$W^s_{\mathrm{loc}}(z_P)$. By Lemma~\ref{lem:ch-inclination} there are, for every $j\ge1$,
$k_j$, $\Delta_j'\subset\Delta_P$ and $C^1$ maps $h_j$ on $D^u_{r_P}$ with
$\mathsf T^{q_Pk_j}(\Delta_j')=\Psi_P(\operatorname{graph}h_j)$ and
$\sup|h_j|+\sup\|Dh_j\|<1/j$; the intermediate images lie in $\Psi_P(Q_{r_P})$, and by
\ref{chD2} and Lemma~\ref{lem:br-reach}\,(c), $\Psi_P(\operatorname{graph}h_j)\subset\check
R_*$.

\emph{The strip.} For $\vartheta\in[0,1]$ let
$w_\vartheta=(\pi_-|_{\mathcal U_{\mathrm i}})^{-1}(\beta(\vartheta))\in\tilde\fM^\circ$, where\/
$\mathcal U_{\mathrm i}$ is the chart of $S_{\mathrm i}$. For an integer $N\ge0$ let
$k_N=-(K_\beta+N)q_P$ and $c_N(\vartheta)=f^{k_N}(\beta(\vartheta))$. By \eqref{eq:br-tails},
for large $N$,
\[
 \sigma_\vartheta:=T_d^{-k_N}\tilde z_{w_\vartheta}(k_Nd)=\mathsf W^u\bigl(0,c_N(\vartheta),
 \eta(\vartheta)\bigr),
\]
where $\eta(\vartheta)$ is continuous and\/ $|\eta(\vartheta)|\le r_f\,e^{-\mu_f(s(w_\vartheta)
-\tau_{\max}-k_Nd)}$ tends to zero uniformly as $N\to\infty$. A point
$\mathsf W^u(0,c,\eta)$ with $c\in f^{-Nq_P}(W^u_B)$ and\/ $|\eta|$ small has backward images
$\mathsf T^{-q_Pi}\mathsf W^u(0,c,\eta)=\mathsf W^u(0,f^{-q_Pi}c,\eta^{(i)})$ with
$|\eta^{(i)}|\le C_f|\eta|$, whose bases tend to $\zeta_P$ uniformly; so for $N$ large and\/
$|\eta|\le\rho_P$ small all these images lie in $N_P$, and the point lies in
$W^u_{\mathrm{loc}}(z_P)$ by Lemma~\ref{lem:ch-local}\,(a). We fix such $N$ and $\rho_P$, with
$\rho_P\le r_1$ and\/ $|\eta(\vartheta)|<\rho_P/2$; thus\/ $|\eta(\vartheta)|<r_1/2$, as
Lemma~\ref{lem:br-transport} requires for $k_-=k_N$. The map
$(\vartheta,\eta)\mapsto\mathsf W^u(0,c_N(\vartheta),\eta)$
on $(-\delta_\beta,1+\delta_\beta)\times B_{\rho_P}$ is a $C^1$ embedding into the
$m$-dimensional manifold $W^u_{\mathrm{loc}}(z_P)$; so there is a $C^1$ map $U(\vartheta,\eta)$
with values in $D^u_{r_P}$ such that\/ $\Psi_P(0,U(\vartheta,\eta))=\mathsf W^u(0,c_N(\vartheta),
\eta)$.

\emph{The future side.} By Lemma~\ref{lem:fx-sides}\,(a), on the part of\/ $\hat{\mathcal S}$
where $\lambda_Y\in\mathsf J$ the future side is the zero set of the submersion
\[
 \mathcal G_+=\bigl(\lambda_z-v_+(Q,\lambda_Y),\ \lambda_s-e_+(Q,\lambda_Y)\bigr)
\]
with values in\/ $\R^{m-2}\times\R$, and the points of\/ $\tilde\fM^\circ$ have
$\lambda_Y\in\mathsf J$ (Section~\ref{ss:fx-meet}). Let $\tau(\vartheta)=s(w_\vartheta)-k_Nd$,
a continuous function, let $\mathrm{pr}$ be the projection along the flow onto\/
$\hat{\mathcal S}$ in a flow box of the compact arc $\{w_\vartheta\}$ (it exists as in
Lemma~\ref{lem:br-transport}, by compactness), and put
\[
 G_j(\vartheta,\eta)=\mathcal G_+\Bigl(\mathrm{pr}\,\Phi^{\tau(\vartheta)}T_d^{k_N}\Psi_P
 \bigl(h_j(U),U\bigr)\Bigr),\qquad U=U(\vartheta,\eta),
\]
and $G_0$ the same expression with $h_j$ replaced by $0$, so that
\[
 G_0(\vartheta,\eta)=\mathcal G_+\bigl(\mathrm{pr}\,\Phi^{\tau(\vartheta)}T_d^{k_N}
 \mathsf W^u(0,c_N(\vartheta),\eta)\bigr).
\]
By the definition of\/ $\sigma_\vartheta$ and of $\eta(\vartheta)$, for $\eta=\eta(\vartheta)$
the argument of\/ $\mathrm{pr}$ in the last formula is the point $w_\vartheta$ itself.
The arc $\{w_\vartheta\}$ is compact and lies in the open set on which\/ $\mathrm{pr}$ and\/
$\mathcal G_+\circ\mathrm{pr}$ are defined, the solutions depend continuously on the initial
points, and $\sup|h_j|\to0$. Hence there are $\epsilon_1\in(0,\rho_P/2)$ and $j_1$ such that
the functions $G_0$ and $G_j$, $j\ge j_1$, are defined and continuous on the compact set
\[
 \mathsf N_1=\bigl\{(\vartheta,\eta):\ \vartheta\in[0,1],\
 |\eta-\eta(\vartheta)|\le\epsilon_1\bigr\} ;
\]
they are of class $C^1$ in $\eta$, and $G_j\to G_0$, $D_\eta G_j\to D_\eta G_0$
uniformly on\/ $\mathsf N_1$, because $h_j\to0$ in $C^1$. We have
$G_0(\vartheta,\eta(\vartheta))=0$, since $w_\vartheta$ lies on the future side. By Lemma~\ref{lem:br-transport}\,(b) the map
$\eta\mapsto\mathrm{pr}\,\Phi^{\tau(\vartheta)}T_d^{k_N}\mathsf W^u(0,c_N(\vartheta),\eta)$ is an
immersion of a neighbourhood of $\eta(\vartheta)$ onto an open part of\/
$\mathfrak f_-(w_\vartheta)$; by Lemma~\ref{lem:fx-surface}\,(c), $T\mathfrak f_-(w_\vartheta)$
meets $T\hat{\mathcal W}^+=\ker D\mathcal G_+$ only in $0$, and the dimensions are $m-1$. Hence
$M_\vartheta=D_\eta G_0(\vartheta,\eta(\vartheta))$ is invertible, and continuous in
$\vartheta$. Let $m_0=\max_\vartheta\|M_\vartheta^{-1}\|$, choose $\epsilon_0\in(0,\epsilon_1]$ with
$\|D_\eta G_0(\vartheta,\eta)-M_\vartheta\|\le1/(4m_0)$ for\/
$|\eta-\eta(\vartheta)|\le\epsilon_0$, and let $j$ be so large that\/
$\|D_\eta G_j-D_\eta G_0\|\le1/(4m_0)$ and $|G_j(\vartheta,\eta(\vartheta))|\le\epsilon_0/(2m_0)$
on\/ $\mathsf N_1$. Then $\eta\mapsto\eta-M_\vartheta^{-1}G_j(\vartheta,\eta)$ maps the closed ball\/
$|\eta-\eta(\vartheta)|\le\epsilon_0$ into itself and is a contraction with the constant
$\frac12$; its fixed point $\eta_j(\vartheta)$ depends continuously on $\vartheta$ and tends to
$\eta(\vartheta)$ uniformly as $j\to\infty$.

\emph{A reachable point over $C_{\mathrm i}$.} The points
$p_\vartheta=\mathrm{pr}\,\Phi^{\tau(\vartheta)}T_d^{k_N}\Psi_P(h_j(U),U)$,
$U=U(\vartheta,\eta_j(\vartheta))$, lie on the future side, close to $w_\vartheta$, hence in\/
$\hat{\mathcal W}^+_\circ$; they are reachable by Lemma~\ref{lem:br-reach}\,(c). The curve
$\vartheta\mapsto\pi_+(p_\vartheta)$ is continuous and, for large $j$, uniformly close to
$S_{\mathrm i}(\beta(\vartheta))$, so its end points lie in different components of the
complement of $C_{\mathrm i}$, and there is $\vartheta_*$ with $x_1=\pi_+(p_{\vartheta_*})\in
C_{\mathrm i}$. By \eqref{eq:br-tails} for the point $p_{\vartheta_*}$ of\/
$\hat{\mathcal W}^+_\circ$, for large $k$ the reachable point $\tilde z_{p_{\vartheta_*}}(kd)$
lies in the interior of $D_a(kd,f^k(x_1))$.

\emph{All of $C_{\mathrm i}$.} Thus there is $x_2=f^k(x_1)\in C_{\mathrm i}$ such that the
interior of $D_a(x_2)$ contains a point $\mathsf W^s(0,x_2,\xi_2)\in\check R_*$. Since\/
$\check R_*$ is open and the norm and the fibres are continuous, there is an open arc $I$ of
$C_{\mathrm i}$ around $x_2$ such that $\mathsf W^s(0,x,\xi_2)\in\check R_*\cap D_a(x)$ for
$x\in I$. If $D_a(x)$ contains a reachable point, then so does $D_a(f(x))$, by
\eqref{eq:br-step} and Lemma~\ref{lem:br-reach}\,(c). The map $f$ on $C_{\mathrm i}$ is
conjugate to an irrational rotation, so the backward orbit of every point of $C_{\mathrm i}$
meets $I$ \textup{(}Lemma~\ref{lem:wd-minimal}\,(b)\textup{)}. Hence $D_a(x)$ contains a
reachable point for every $x\in C_{\mathrm i}$. If $x\in C_{\mathrm i}\cap K$, then
$D_a(x)\subset\overline W_*$ by Lemma~\ref{lem:br-support}\,(b), and\/
$\check R\cap\overline W\ne\varnothing$, contrary to Lemma~\ref{lem:br-reach}\,(a).
\end{proof}

The compactness of the strip over $\beta_P$, which the argument needs, is provided by the
definition of a compact arc: the arc is contained in one embedded arc $f^{K_\beta q_P}(W^u_B)$,
so a single backward time brings all its points into the local unstable manifold of the
cycle.

\subsection{The boundary of the region of the entrance}\label{ss:br-boundary}
We work in the central chart; the topological notions do not depend on the chart. From
now on $(\theta,r)$ are the coordinates of the central chart; the radius $r$ and the integer
$q$ of Lemma~\ref{lem:br-slope} are not used any more. If
$C_{\mathrm i}$ lies below\/ $\Gamma_0$, we compose the central chart with the reflection
$(\theta,r)\mapsto(-\theta,2r_{\mathrm c}-r)$; this preserves the form $dr\wedge d\theta$, the
circle\/ $\Gamma_0$, the graphs and the Lipschitz graphs, and it changes the sign in
\eqref{eq:br-twist} into $-\sign c(E)$. The reflected map is not a chart of the ring in the
sense of Section~\ref{ss:fx-charts}, but only the properties just listed are used. So we
assume that $C_{\mathrm i}=\{r=u(\theta)\}$ lies above\/ $\Gamma_0$, and that the twist has the
sign $\sigma_{\mathrm c}\sign(r-r_{\mathrm c})$, $\sigma_{\mathrm c}=\pm1$. The circle $C_{\mathrm o}$ lies
in the end ring of the other end, which lies below\/ $\Gamma_0$, between its two edges; let
$E_{\mathrm o}=\{r=e(\theta)\}$ be the edge for which $C_{\mathrm o}$ lies between $E_{\mathrm o}$
and\/ $\Gamma_0$, and $C_{\mathrm o}=\{r=c_{\mathrm o}(\theta)\}$. All these functions are of
class $C^1$, and $e<c_{\mathrm o}<r_{\mathrm c}<u$. Let
\[
 \mathbb A=\{e(\theta)\le r\le u(\theta)\},\qquad S_{\mathrm o}^\flat=\{e(\theta)\le r\le
 c_{\mathrm o}(\theta)\},\qquad\mathsf L=(K\cap\mathbb A)\cup S_{\mathrm o}^\flat .
\]
These sets are compact and lie in\/ $\Phi_{\mathrm c}(\Int\fA_{\mathrm f})$. An annulus
between two disjoint invariant essential graphs is invariant under $f^{\pm1}$ (the argument
of Section~\ref{ss:ring-rings}); so\/ $\mathbb A$, $S_{\mathrm o}^\flat$ and\/ $\mathsf L$ are
invariant. The top edge $C_{\mathrm i}$ does not meet\/ $\mathsf L$. Let\/ $\mathsf V$ be the
component of\/ $\mathbb A\setminus\mathsf L$ which contains $C_{\mathrm i}$, and
\[
 \mathsf B=\mathbb A\setminus\mathsf V,\qquad\mathsf B_0=\text{the component of\/ $\mathsf B$
 which contains } S_{\mathrm o}^\flat,\qquad\mathsf F=\partial_{\mathbb A}\mathsf B_0 ,
\]
the boundary relative to\/ $\mathbb A$. We regard\/ $\T\times\R$ as the sphere $\mathbb S$ with
two points removed; the \emph{top cap} $D_{\mathrm t}=\{r\ge u(\theta)\}\cup\{\infty\}$ and the
\emph{bottom cap} $D_{\mathrm b}=\{r\le e(\theta)\}\cup\{-\infty\}$ are closed discs in
$\mathbb S$, and\/ $\mathbb A=\mathbb S\setminus(\Int D_{\mathrm t}\cup\Int D_{\mathrm b})$ \textup{(}Figure~\ref{fig:barrier}\textup{)}.

\input{figures/fig-barrier}

\begin{lemma}[the boundary]\label{lem:br-boundary}
\begin{enumerate}[label=\textup{(\alph*)},leftmargin=*]
\item $\mathsf V$, $\mathsf B$, $\mathsf B_0$, $\mathsf F$ are invariant under $f$;
$\mathsf V$ is open in\/ $\mathbb A$ and contains a collar of $C_{\mathrm i}$; $\mathsf F$ is
compact and nonempty.
\item $\mathsf F\subset\overline{\mathsf V}$ and $\mathsf F\subset K$; $\mathsf F$ lies in the
closed annulus between $C_{\mathrm o}$ and $C_{\mathrm i}$ and does not meet $C_{\mathrm i}$.
\item Let $D_0=\mathsf B_0\cup D_{\mathrm b}$ and\/ $\mathsf U=\mathbb S\setminus D_0$. Then
$D_0$ is compact and connected, $\mathsf U$ is open, connected and contains $D_{\mathrm t}$,
$\partial\mathsf U=D_0\cap\overline{\mathsf U}=\mathsf F$, and\/ $\mathsf U$ is a component of
$\mathbb S\setminus\mathsf F$.
\item $\mathsf F$ is connected.
\end{enumerate}
\end{lemma}

\begin{proof}
(a) $\mathbb A$ is a compact connected and locally connected space, $\mathbb A\setminus\mathsf
L$ is open in it, so its components are open. The image of\/ $\mathsf V$ is a component of\/
$\mathbb A\setminus\mathsf L$ containing $f(C_{\mathrm i})=C_{\mathrm i}$, hence equals\/
$\mathsf V$; then\/ $\mathsf B$ is invariant, $f(\mathsf B_0)$ is the component of\/ $\mathsf
B$ containing $f(S^\flat_{\mathrm o})=S^\flat_{\mathrm o}$, and $\mathsf F$ is invariant. The
compact set $C_{\mathrm i}$ has a positive distance from the compact set\/ $\mathsf L$, so the
set of the points of\/ $\mathbb A$ with $u(\theta)-\delta<r\le u(\theta)$ is, for small
$\delta$, a connected subset of\/ $\mathbb A\setminus\mathsf L$ containing $C_{\mathrm i}$, and
lies in\/ $\mathsf V$. $\mathsf B$ is closed, so its component $\mathsf B_0$ is compact, and
$\mathsf F$ is compact. If\/ $\mathsf F$ were empty, $\mathsf B_0$ would be open and closed in
the connected space\/ $\mathbb A$, but $\emptyset\ne\mathsf B_0\ne\mathbb A$.

(b) Let $x\in\mathsf F$; then $x\in\mathsf B_0$. If $x\notin\overline{\mathsf V}$, there is a
connected neighbourhood $N$ of $x$ in\/ $\mathbb A$ disjoint from\/ $\mathsf V$; then
$N\subset\mathsf B$, $\mathsf B_0\cup N$ is connected, so $N\subset\mathsf B_0$, contrary to
$x\in\partial_{\mathbb A}\mathsf B_0$. So $x\in\overline{\mathsf V}\setminus\mathsf V$. If
$x\notin\mathsf L$, the component of $x$ in\/ $\mathbb A\setminus\mathsf L$ is open, meets
$\mathsf V$, hence is\/ $\mathsf V$, which is impossible; so $x\in\mathsf L$. The set
$\Int_{\mathbb A}S^\flat_{\mathrm o}$ lies in the interior of\/ $\mathsf B_0$, so $x$ is in it
only if $x\notin\mathsf F$; hence $x\in K$ or $x\in C_{\mathrm o}\subset K$
\textup{(}Lemma~\ref{lem:br-ends}\textup{)}. The collar of (a) lies in\/ $\mathsf V$ and is
open in\/ $\mathbb A$, so it does not meet $\overline{\mathsf B_0}=\mathsf B_0$.

(c) $D_0$ is the union of two compact connected sets which meet along $E_{\mathrm o}$. Each
component\/ $\mathsf B'$ of\/ $\mathsf B$ meets $\overline{\mathsf V}$. Indeed, otherwise, by
Lemma~\ref{lem:wd-qc} applied to the compact space $\mathsf B$, $\mathsf B'$ is the
intersection of the sets which are open and closed in\/ $\mathsf B$ and contain $\mathsf B'$;
their complements cover the compact set\/ $\mathsf B\cap\overline{\mathsf V}$, so there is a
set\/ $\mathsf Q\supset\mathsf B'$, open and closed in\/ $\mathsf B$, with\/ $\mathsf
Q\cap\overline{\mathsf V}=\varnothing$. It is closed in\/ $\mathbb A$; and if\/ $\mathsf Q=\mathsf
B\cap O$ with $O$ open in\/ $\mathbb A$, then $O\setminus\overline{\mathsf V}\subset\mathsf B
\cap O=\mathsf Q\subset O\setminus\overline{\mathsf V}$, so\/ $\mathsf Q$ is open in\/ $\mathbb A$
as well. This contradicts the connectedness of\/ $\mathbb A$, since\/ $\mathsf V\ne\varnothing$.
Now $\mathsf U=D_{\mathrm t}\cup\mathsf V\cup\bigcup\mathsf B'$, the union over the components
$\mathsf B'\ne\mathsf B_0$ of\/ $\mathsf B$. Each $\mathsf V\cup\mathsf B'$ is connected, as the
union of two connected sets one of which meets the closure of the other; all of them contain
$\mathsf V$, and $D_{\mathrm t}$ meets\/ $\mathsf V$ in $C_{\mathrm i}$. So\/ $\mathsf U$ is
connected, and it is open since $D_0$ is closed. A point of\/ $E_{\mathrm o}$ or of\/
$\Int D_{\mathrm b}$ has a neighbourhood in $D_{\mathrm b}\cup S^\flat_{\mathrm o}\subset D_0$, so
$\overline{\mathsf U}\cap D_0\subset\mathsf B_0\setminus E_{\mathrm o}$. A point $x$ of\/
$\mathsf B_0\cap\overline{\mathsf U}$ does not lie on $C_{\mathrm i}\subset\mathsf V$, so near
$x$ the points of\/ $\mathsf U$ lie in\/ $\mathbb A\setminus\mathsf B_0$, and
$x\in\partial_{\mathbb A}\mathsf B_0=\mathsf F$. Conversely,
$\mathsf F\subset\mathsf B_0\subset D_0$ and every point of\/ $\mathsf F$ is a limit of points of\/
$\mathbb A\setminus\mathsf B_0\subset\mathsf U$. Hence $\partial\mathsf U=\overline{\mathsf U}
\cap D_0=\mathsf F$. Finally $\mathsf U$ is connected, open, disjoint from\/ $\mathsf F$, and
closed in\/ $\mathbb S\setminus\mathsf F$, since $\overline{\mathsf U}=\mathsf U\cup\mathsf F$;
so it is a component of\/ $\mathbb S\setminus\mathsf F$.

(d) Suppose $\mathsf F=\mathsf F_1\cup\mathsf F_2$ with disjoint nonempty compact sets. The
function
\[
 \varphi=\frac{\dist(\cdot,\mathsf F_1)}{\dist(\cdot,\mathsf F_1)+\dist(\cdot,\mathsf F_2)}
\]
is continuous on $D_0$, equal to $0$ on\/ $\mathsf F_1$ and to $1$ on\/ $\mathsf F_2$. Let
$\bar\varphi:\mathbb S\to\R/\Z$ be $\varphi\bmod1$ on $D_0$ and $0$ on $\overline{\mathsf U}$;
the two definitions agree on $D_0\cap\overline{\mathsf U}=\mathsf F$, and both sets are
closed, so $\bar\varphi$ is continuous. Since $\mathbb S$ is simply connected and locally
path connected, $\bar\varphi$ has a continuous lift $\tilde\varphi:\mathbb S\to\R$
\cite[Proposition~1.33]{Hatcher02}. On the connected set $\overline{\mathsf U}$ the lift is
integer valued, hence equal to a constant $n_1$; on the connected set $D_0$ the function
$\tilde\varphi-\varphi$ is integer valued,
hence equal to a constant $n_2$. On\/ $\mathsf F_1$ this gives $n_1=n_2$, on\/ $\mathsf F_2$
it gives $n_1=n_2+1$, a contradiction.
\end{proof}

\subsection{Birkhoff's theorem}\label{ss:br-birkhoff}
We use Birkhoff's theorem on the invariant domains of area-preserving twist maps of the
annulus; for Birkhoff's theory we refer to \cite[Chapter~I]{Herman83}. We quote the theorem
in the formulation of C.~Labrousse
\cite[Section~4.2, Definition~4.3 and Theorem~5]{Labrousse12}, in which the hypothesis on
the topology of the domain is the connectedness of its boundary; the classical formulation
is recalled after the statement. Let $C=\T\times[0,1)$ with the form $d\theta\wedge dr$
\textup{(}Labrousse allows $\T\times[a,b)$, $b\le\infty$\textup{)}. An \emph{area-preserving
twist map} on $C$ is a diffeomorphism $f:C\to C$ such that
\begin{enumerate}[label=\textup{(\roman*)},leftmargin=*]
\item $f$ preserves the form;
\item $f$ preserves the boundary\/ $\T\times\{0\}$ in the sense that there are $\epsilon>0$ and
$c\in(0,1)$ with $f(\T\times[0,\epsilon))\subset\T\times[0,c)$;
\item for every lift $F=(F_1,F_2)$ of $f$, $\partial F_1/\partial r>0$.
\end{enumerate}
A point is \emph{nonwandering} if every neighbourhood\/ $\mathcal O$ of it satisfies
$f^n(\mathcal O)\cap\mathcal O\ne\varnothing$ for some $n\ge1$.

\begin{theorem}[Birkhoff; {\cite[Theorem~5]{Labrousse12}}]\label{thm:br-birkhoff}
Let $f:C\to C$ be an area-preserving twist map. Let $D$ be an $f$-invariant relatively compact
open domain containing\/ $\T\times\{0\}$ and with connected boundary $\partial D$. Assume that
every point of $D$ is nonwandering. Then $\partial D$ is the graph of a Lipschitz function from
$\T$ to $(0,1)$.
\end{theorem}

Here a domain is a connected open set, relative compactness and the boundary refer to the
space $C$, and the diffeomorphisms are of class $C^1$, which is the class of the map to which
the theorem is applied below. In the classical formulation the hypothesis on $D$ is that it
is an invariant open set homeomorphic to\/ $\T\times[0,1)$ which contains\/ $\T\times\{0\}$,
instead of the connectedness of its boundary: for a homeomorphism which deviates the
verticals and an invariant, relatively compact open set of this kind which consists of
nonwandering points, the boundary is the graph of a continuous function
\textup{(}\cite[p.~41]{Fathi83}, the appendix to Chapter~I of \cite{Herman83}\textup{)}, and
for a twist diffeomorphism of class $C^1$ this function is Lipschitz, which is a part of
Birkhoff's theory \cite[Chapter~I]{Herman83}. In our application both hypotheses hold \textup{(}see the end
of the proof of Lemma~\ref{lem:br-graph}\textup{)}.

\begin{lemma}[the boundary is a graph]\label{lem:br-graph}
Either\/ $\mathsf F=\Gamma_0$, or\/ $\mathsf F$ does not meet\/ $\Gamma_0$ and is the graph
of a Lipschitz function in the central chart.
\end{lemma}

\begin{proof}
\emph{Case $\mathsf F\cap\Gamma_0\ne\varnothing$.} The set $\mathsf F\cap\Gamma_0$ is closed,
nonempty and invariant, and $f$ is minimal on\/ $\Gamma_0$; so\/ $\Gamma_0\subset\mathsf F$.
Suppose $\mathsf F$ contains a point $x\notin\Gamma_0$, say at the vertical distance
$\delta>0$ from\/ $\Gamma_0$. Let\/ $\Gamma'$ be an approximating circle on the side of $x$
whose function differs from $r_{\mathrm c}$ by less than $\delta$; it lies between\/ $\Gamma_0$ and $x$,
in\/ $\Int\mathbb A$. The complement of the essential graph\/ $\Gamma'$ in\/ $\T\times\R$ has two
components; the connected set\/ $\mathsf F$ meets both, so it meets\/ $\Gamma'$, and contains
it, since $f$ is minimal on\/ $\Gamma'$. The connected set\/ $\mathsf U$ contains the top cap
and does not meet\/ $\Gamma_0\cup\Gamma'$; hence it lies in the component of the complement of
the upper of the two circles which contains the top cap, and its closure does not meet the
lower circle. This contradicts $\partial\mathsf U=\mathsf F\supset\Gamma_0\cup\Gamma'$. So\/
$\mathsf F=\Gamma_0$.

\emph{Case $\mathsf F\cap\Gamma_0=\varnothing$.} Then the compact connected set\/ $\mathsf F$
lies on one side of\/ $\Gamma_0$ at a positive distance from it. Choose an approximating
circle\/ $\Gamma'=\{r=\psi'(\theta)\}$ on this side between\/ $\Gamma_0$ and\/ $\mathsf F$, and
let\/ $\mathbb A'\subset\mathbb A$ be the closed annulus between\/ $\Gamma'$ and the edge of\/
$\mathbb A$ on the side of\/ $\mathsf F$; it is invariant, $\mathsf F\subset\Int\mathbb A'$, and
by \eqref{eq:br-twist} the derivative $\partial_r\theta_1$ has a constant strict sign on\/
$\mathbb A'$. One edge of\/ $\mathbb A'$ lies in\/ $\mathsf U$ and the other one in\/
$\mathbb S\setminus\overline{\mathsf U}$: if\/ $\mathsf F$ lies above\/ $\Gamma_0$, then
$C_{\mathrm i}\subset\mathsf U$, and the connected set $\{r\le\psi'(\theta)\}\cup D_{\mathrm b}$
does not meet $\partial\mathsf U$ and contains points of the interior of $D_0$, so it does not
meet\/ $\overline{\mathsf U}$; if\/ $\mathsf F$ lies below\/ $\Gamma_0$, then the connected set
$\{r\ge\psi'(\theta)\}\cup D_{\mathrm t}$ does not meet $\partial\mathsf U$ and contains
$D_{\mathrm t}$, so it lies in\/ $\mathsf U$, while the edge $E_{\mathrm o}$ lies in the interior
of $D_0$. Let $\mathfrak e_{\mathsf U}$ and $\mathfrak e'$ be the edges of\/ $\mathbb A'$ in\/
$\mathsf U$ and outside $\overline{\mathsf U}$, and
\[
 D=\mathsf U\cap\mathbb A' .
\]
Then $D$ is open in\/ $\mathbb A'$, contains $\mathfrak e_{\mathsf U}$, and its closure does not
meet $\mathfrak e'$. It is invariant, since\/ $\mathbb A'\cap\mathsf U=\mathbb A'\setminus\mathsf
B_0$. It is connected: the part of\/ $\mathsf U$ beyond $\mathfrak e_{\mathsf U}$, together with
$\mathfrak e_{\mathsf U}$, is a closed set $\Omega$ with $\Omega\cap\mathbb A'=\mathfrak
e_{\mathsf U}$, and $\mathsf U\setminus\Omega\subset\mathbb A'$; a path in the open connected set\/
$\mathsf U$ between two points of $D$ can be modified between its first and its last point in
$\Omega$, which lie on $\mathfrak e_{\mathsf U}$, by an arc of this circle. Its boundary
relative to\/ $\mathbb A'$ is $\overline{\mathsf U}\cap\mathbb A'\setminus\mathsf U=\mathsf F$.
Every point of $D$ is nonwandering for $f$: if\/ $\mathcal O\subset D$ is open and nonempty, the
sets $f^n(\mathcal O)$, $n\ge0$, lie in $D$ and have the same positive area, so two of them
meet, and $f^{n}(\mathcal O)\cap\mathcal O\ne\varnothing$ for some $n\ge1$.

\emph{Straightening.} Let\/ $\mathbb A'=\{l(\theta)\le r\le\upsilon(\theta)\}$ with $C^1$
functions $l<\upsilon$, $\varpi=\upsilon-l$, $I=\int_0^1\varpi$, and
\[
 \chi(\theta,r)=(x,\rho),\qquad x=I^{-1}\int_0^\theta\varpi(t)\,dt,\qquad\rho=\frac{r-l(\theta)}
 {\varpi(\theta)} .
\]
The map $\chi$ is a $C^1$ diffeomorphism of\/ $\mathbb A'$ onto\/ $\T\times[0,1]$ whose lift
commutes with the translation by $(1,0)$; its Jacobian is $(\varpi/I)(1/\varpi)=1/I$, so
$\chi_*(dr\wedge d\theta)=I\,d\rho\wedge dx$, and $\hat f=\chi f_{\mathrm c}\chi^{-1}$ preserves
$d\rho\wedge dx$. The angle of the image is $x_1=I^{-1}\int_0^{\theta_1}\varpi$, so
$\partial x_1/\partial\rho=I^{-1}\varpi(\theta_1)\,\varpi(\theta)\,\partial_r\theta_1$ has the sign of
$\partial_r\theta_1$. If this sign is negative we replace $\hat f$ by $\hat f^{-1}$: since the Jacobian
determinant of $\hat f$ is one, the upper right entry of the derivative of $\hat f^{-1}$ at
the point $\hat f(p)$, which is the inverse matrix $(D\hat f(p))^{-1}$, is minus the upper
right entry of $D\hat f(p)$. If $\chi(\mathfrak e_{\mathsf U})$ is
the circle $\rho=1$, we compose with the reflection $(x,\rho)\mapsto(-x,1-\rho)$, which preserves
the form and the sign of $\partial x_1/\partial\rho$. The invariance of $D$ and the
nonwandering property are preserved by these operations. Let now $C=\T\times[0,1)$, the image
of\/ $\mathbb A'\setminus\mathfrak e'$. The resulting map is a $C^1$ diffeomorphism of $C$
onto itself, it preserves the form, its lift satisfies (iii), and (ii) holds since it maps
$\T\times\{0\}$ onto itself and is uniformly continuous on the compact image of\/ $\mathbb A'$.
The image of $D$ is an invariant connected open subset of $C$ which contains\/ $\T\times\{0\}$,
whose closure in $C$ is compact because $\overline D\cap\mathfrak e'=\varnothing$, whose boundary
in $C$ is the image of\/ $\mathsf F$, connected by Lemma~\ref{lem:br-boundary}\,(d), and whose
points are nonwandering. By Theorem~\ref{thm:br-birkhoff} the image of\/ $\mathsf F$ is the
graph $\rho=\varphi(x)$ of a Lipschitz function. Hence\/
$\mathsf F=\{r=l(\theta)+\varpi(\theta)\varphi(x(\theta))\}$, a Lipschitz graph, since $l$, $\varpi$ and
$x$ are of class $C^1$.

\emph{The domain is an annulus.} We add that $D$ is homeomorphic to\/ $\T\times[0,1)$, by a
homeomorphism which maps $\mathfrak e_{\mathsf U}$ onto\/ $\T\times\{0\}$; this is not used
in the proof above, but it shows that the theorem applies also in the formulations in
which the domain is assumed to be such an annulus. The set\/ $\mathsf U$ is a component of
the complement of the connected compact set\/ $\mathsf F$ in the sphere\/ $\mathbb S$; the
complement of\/ $\mathsf U$ is the union of\/ $\mathsf F$ and of the other components,
whose closures meet\/ $\mathsf F$, so it is connected, and therefore\/ $\mathsf U$ is
simply connected and, by the Riemann mapping theorem, homeomorphic to the plane. The
circle $\mathfrak e_{\mathsf U}$ is a Jordan curve in\/ $\mathsf U$. The closed disc of the
sphere which it bounds on the side opposite to\/ $\mathbb A'$ is connected, contains
$\mathfrak e_{\mathsf U}\subset\mathsf U$ and does not meet\/ $\mathsf F$, so it lies in\/
$\mathsf U$; hence it is the set $\Omega$, and
$D=\mathsf U\setminus\Int\Omega$. By the theorem of Schoenflies there is a homeomorphism
of\/ $\mathsf U$ onto the plane which maps $\Omega$ onto the closed unit disc; it maps $D$
onto the complement of the open unit disc, which is homeomorphic to\/ $\T\times[0,1)$.
\end{proof}

The theorem is applied only on an annulus on one side of the central circle, where the
twist has a strict sign up to both edges; no statement about the points of zero twist is
needed. The straightening is of class $C^1$, which is the class of the edges; the cited
theorem requires a diffeomorphism, and no smoothing of the edges is needed.

\subsection{Rotation number and the allowed region}\label{ss:br-rotation}

\begin{lemma}[irrational rotation]\label{lem:br-irrational}
Let\/ $\Reg$ satisfy \ref{Pe1} and \ref{Pe3}, and let\/ $\Gamma\subset\Int\fA_{\mathrm f}$ be
an essential invariant circle which is a Lipschitz graph in the central chart. Then the
homeomorphism induced by $f$ on\/ $\Gamma$ preserves the orientation and has an irrational
rotation number.
\end{lemma}

\begin{proof}
In the central chart let\/ $\tilde\Gamma=\{r=\psi(\theta)\}$ be the lifted circle and $\hat g$
the lift of the induced map, $f_{\mathrm c}(\theta,\psi(\theta))=(\hat g(\theta),\psi(\hat
g(\theta)))$. The lift of $f_{\mathrm c}$ commutes with the translation by $(1,0)$, so $\hat
g(\theta+1)=\hat g(\theta)+1$; $\hat g$ is injective and continuous, hence increasing. Suppose
that its rotation number is $M/q$ in lowest terms, and let $G=\hat g^q-M$, a lift of rotation
number $0$. Then $G$ has a fixed point: otherwise $G(\theta)-\theta$ has a constant sign and,
by periodicity and compactness, $|G(\theta)-\theta|\ge\delta>0$, so\/
$|G^n(\theta)-\theta|\ge n\delta$, and the rotation number would not vanish. Let
$G_{\mathrm c}=f_{\mathrm c}^q-(M,0)$ on the lifted chart; the fixed points of $G$ correspond to
the points $\tilde\zeta=(\xi,\psi(\xi))$ of\/ $\tilde\Gamma$ fixed by $G_{\mathrm c}$. Such a point
is a periodic point of $f$ whose lifted orbit satisfies $F^q(\tilde\zeta)=\tilde\zeta+(M,0)$, and
$q$ is minimal, since every periodic point on\/ $\Gamma$ has the rotation number $M/q$. By
Lemma~\ref{lem:br-facts}\,(a) it gives a cycle in $\Reg$ whose multipliers include the
eigenvalues of $A=DG_{\mathrm c}(\tilde\zeta)$, which are conjugate to those of $Df^q$; by
\ref{Pe1} none of them is a root of unity.

\emph{The fixed point is hyperbolic.} Since $\det A=1$, the eigenvalues are $\lambda,\lambda^{-1}$.
If they lie on the unit circle, they are not real ($\pm1$ are roots of unity), so
$\lambda=e^{2\pi i\alpha}$ with $\alpha$ irrational, and $A$ is conjugate over\/ $\R$ to the
rotation by the angle $2\pi\alpha$. Let $\Lambda$ be the set of the limits of the unit vectors
$(z-\tilde\zeta)/|z-\tilde\zeta|$ as $z\to\tilde\zeta$ along\/ $\tilde\Gamma$ from the right; it
is compact and nonempty, and, since $\psi$ is Lipschitz with a constant $L$, it lies in the arc
of the directions $(\cos\phi,\sin\phi)$ with\/ $|\phi|\le\arctan L$. The map $G_{\mathrm c}$
maps the right half of\/ $\tilde\Gamma$ near $\tilde\zeta$ into itself, because $G$ is
increasing and fixes $\xi$; and
$(G_{\mathrm c}(z)-\tilde\zeta)/|z-\tilde\zeta|=A(z-\tilde\zeta)/|z-\tilde\zeta|+o(1)$. Hence
$v\in\Lambda$ implies $Av/|Av|\in\Lambda$. Conjugating by a linear map $P$ with $P^{-1}AP$ a
rotation, the set of the directions of $P^{-1}v$, $v\in\Lambda$, is a nonempty closed subset of
the circle of directions invariant under an irrational rotation, hence the whole circle; then
$\Lambda$ contains all the directions, a contradiction. So\/ $|\lambda|\ne1$, the cycle is
hyperbolic, and $\tilde\zeta$ is a hyperbolic, hence isolated, fixed point of $G_{\mathrm c}$.

\emph{Connections.} The set of the fixed points of $G$ is thus closed, discrete, nonempty and
invariant under $\theta\mapsto\theta+1$. Let $\xi<\xi'$ be neighbouring fixed points (possibly
$\xi'=\xi+1$). On $(\xi,\xi')$ the function $G(\theta)-\theta$ has a constant sign, say positive.
Then for $\theta\in(\xi,\xi')$, $G^k(\theta)\to\xi'$ as $k\to+\infty$ and $G^k(\theta)\to\xi$ as
$k\to-\infty$, so the point $(\theta,\psi(\theta))$ belongs to the unstable curve of
$\tilde\zeta=(\xi,\psi(\xi))$ and to the stable curve of $\tilde\zeta'=(\xi',\psi(\xi'))$ for the
map $G_{\mathrm c}$; in the coordinates $(a,p)$ these are the unstable and the stable curve of
two hyperbolic periodic points of $f$ in\/ $\Int\fA_{\mathrm f}$. Their intersection contains
an arc of\/ $\Gamma$, which is uncountable, contrary to Lemma~\ref{lem:br-facts}\,(c).
\end{proof}

\begin{lemma}[curves in the allowed region]\label{lem:br-curve}
Let\/ $\Gamma=\mathsf F=\{r=\psi(\theta)\}$ be as in Lemma~\textup{\ref{lem:br-graph}}, let\/
$\mathfrak V$ be the allowed region of Theorem~\textup{\ref{thm:br-barrier}} for this circle,
let $\epsilon>0$ and let\/ $\mathsf E$ be a finite set. Then\/ $\Gamma\subset\overline{\mathfrak
V}$, and there is a simple closed curve of class $C^\infty$ in the central chart which lies in\/
$\mathfrak V\cap\{\psi(\theta)<r<\psi(\theta)+\epsilon\}$, is not contractible in\/
$\T\times\R$, and avoids\/ $\mathsf E$.
\end{lemma}

\begin{proof}
\emph{The sets.} The complement of the graph\/ $\Gamma$ in $\mathbb S$ has two components, the
part above\/ $\Gamma$ with the top cap and the part below it with the bottom cap; by
Lemma~\ref{lem:br-boundary}\,(c)\/ $\mathsf U$ is the first one. Hence
$\mathsf B_0=D_0\cap\mathbb A=\{e(\theta)\le r\le\psi(\theta)\}$, and
$\mathsf V\subset\mathsf U\cap\mathbb A=\{\psi(\theta)<r\le u(\theta)\}$. The set\/ $\mathsf
V\setminus C_{\mathrm i}$ is connected: if the collar
$\{u(\theta)-\delta<r\le u(\theta)\}$ lies in\/ $\mathsf V$, the continuous map which replaces $r$
by $\min(r,u(\theta)-\delta/2)$ maps\/ $\mathsf V$ into\/ $\mathsf V\setminus C_{\mathrm i}$, and
joins every point of the collar to its image by a vertical segment in\/ $\mathsf V\setminus
C_{\mathrm i}$; apply it to a path in the open connected, hence path connected, set\/
$\mathsf V$. The set\/ $\mathsf V\setminus C_{\mathrm i}$ lies in the open annulus between
$C_{\mathrm i}$ and\/ $\Gamma$, does not meet $K$, and its closure contains $C_{\mathrm i}$; so
it lies in\/ $\mathfrak V$. By Lemma~\ref{lem:br-boundary}\,(b), $\Gamma=\mathsf F\subset
\overline{\mathsf V}$, and since\/ $\Gamma$ has a positive distance from $C_{\mathrm i}$,
$\Gamma\subset\overline{\mathsf V\setminus C_{\mathrm i}}\subset\overline{\mathfrak V}$.

\emph{A function.} Decrease $\epsilon$ so that $\psi+\epsilon<u$. The component\/
$\mathsf B_0$ of the compact set\/ $\mathsf B$ does not meet the compact set\/
$\mathsf B\cap\{r\ge\psi(\theta)+\epsilon/2\}$; as in the proof of
Lemma~\ref{lem:br-boundary}\,(c) there is a set\/ $\mathsf B_1$, open and closed in\/ $\mathsf
B$, with\/ $\mathsf B_0\subset\mathsf B_1\subset\{r<\psi(\theta)+\epsilon/2\}$. The compact sets\/
$\mathsf B_1$ and\/ $\mathsf B\setminus\mathsf B_1$ are disjoint. Let $O_1$ be an open
neighbourhood of\/ $\mathsf B_1$ in\/ $\T\times\R$ whose closure does not meet\/ $\mathsf
B\setminus\mathsf B_1$ and lies in $\{r<\psi(\theta)+3\epsilon/4\}$, and let
$\chi_1:\T\times\R\to[0,1]$ be a $C^\infty$ function equal to $1$ on a neighbourhood of\/
$\mathsf B_1$ and to $0$ outside $O_1$ \textup{(}a mollification of the indicator function of
an intermediate neighbourhood\textup{)}. On the open strip $\Omega'=\{\psi(\theta)<r<\psi(\theta)
+\epsilon\}\subset\mathbb A$ the function $\chi_1$ equals $1$ near the lower boundary curve,
which lies in\/ $\mathsf B_0$, and $0$ near the upper one.

\emph{A level set.} By Sard's theorem \cite{Sard42} the critical values of\/ $\chi_1|_{\Omega'}$
have measure zero; choose a regular value $c\in(0,1)$ which is not a value of $\chi_1$ at the
points of\/ $\mathsf E$. The level set $L_c=\{x\in\Omega':\chi_1(x)=c\}$ is compact, since it
stays away from the two boundary curves, and is a $C^\infty$ submanifold of dimension one
without boundary; hence it is a finite union of disjoint simple closed $C^\infty$ curves
\cite[Appendix]{Milnor65}. It does not meet\/ $\mathsf B$, because $\chi_1=1$ near\/ $\mathsf
B_1$ and $\chi_1=0$ near\/ $\mathsf B\setminus\mathsf B_1$; so $L_c\subset\Omega'\cap\mathsf
V\subset\mathfrak V$, and $L_c\cap\mathsf E=\varnothing$.

\emph{An essential component.} Let $\tilde\psi$ be a $C^\infty$ function with
$\psi<\tilde\psi$ and so close to $\psi$ that $\chi_1=1$ on $\{\psi<r\le\tilde\psi\}$, and let
$M=\{x:\tilde\psi(\theta)\le r\le\psi(\theta)+\epsilon,\ \chi_1(x)\ge c\}$. This is a compact
$C^\infty$ surface with the boundary $\{r=\tilde\psi(\theta)\}\cup L_c$. By Stokes' formula the
integral of the closed form $d\theta$ over the oriented boundary vanishes; its integral over
the curve $r=\tilde\psi(\theta)$ is $\pm1$. Hence some component $J$ of $L_c$ has
$\int_Jd\theta\ne0$; so $J$ is not contractible in\/ $\T\times\R$, and a lift to the plane of
a parametrization of $J$ satisfies $c(t+1)=c(t)+(n,0)$ with the integer
$n=\pm\int_Jd\theta\ne0$. The curve $J$ has the required properties.
\end{proof}

\subsection{Proof of the theorem}\label{ss:br-proof}
Let $K$ be the set of Section~\ref{ss:br-support}. It is closed, $f(K)=K$ and the implication
of \ref{br-B1} holds by Lemma~\ref{lem:br-support}; $C_{\mathrm o}\subset K$ and $C_{\mathrm
i}\cap K=\varnothing$ by Lemma~\ref{lem:br-ends}. This is \ref{br-B1}. Let\/
$\Gamma=\mathsf F$ \textup{(}Section~\ref{ss:br-boundary}\textup{)}. By
Lemma~\ref{lem:br-graph} it is the central circle or a Lipschitz graph in the central chart;
it is invariant (Lemma~\ref{lem:br-boundary}\,(a)) and lies in\/ $\Int\fA_{\mathrm f}$, so it
is an essential invariant circle in the sense of Section~\ref{ss:fx-suspension}, the central
chart being a chart of the ring (the reflection of Section~\ref{ss:br-boundary} maps
Lipschitz graphs to Lipschitz graphs, so\/ $\Gamma$ is a Lipschitz graph in the central
chart\/ $\Phi_{\mathrm c}$ itself). By Lemma~\ref{lem:br-boundary}\,(b), $\Gamma\subset K$ and\/ $\Gamma$ lies in the closed
annulus between $C_{\mathrm o}$ and $C_{\mathrm i}$ without meeting $C_{\mathrm i}$; this is
\ref{br-B2}. Lemma~\ref{lem:br-irrational} gives \ref{br-B3}. The allowed region contains a
collar of $C_{\mathrm i}$ by the remark after the theorem, and Lemma~\ref{lem:br-curve} gives
$\Gamma\subset\overline{\mathfrak V}$ and the curves of \ref{br-B4} in the chart of
Section~\ref{ss:br-boundary}; the reflection used there preserves the vertical distances,
the class $C^\infty$ and the non-contractibility in\/ $\T\times\R$, so in the central chart\/
$\Phi_{\mathrm c}$ itself these curves lie in the set of the points at a vertical distance
less than $\epsilon$ from the graph\/ $\Gamma$. This is \ref{br-B4}. \qed

\begin{remark}[what is assumed]\label{rem:br-assumed}
The proof uses, besides the exclusions \ref{br-H1}: (1) the statement of
Theorem~\ref{thm:ft-ring}, in particular the strict twist \eqref{eq:br-twist} on each half up to
the central circle and the approximating circles on both sides; (2) the class $C^2$, in the
space variables at a fixed time, of the embedding, of the fibres and of the flow for the
fixed system \textup{(}Section~\ref{ss:br-setting}\textup{)},
which enters the estimates \eqref{eq:br-box} through the second derivatives of\/ $\hat G$;
(3) the definition of the compact arcs of the end data \textup{(}Section~\ref{ss:fx-ends}\textup{)},
which gives the compactness of the strip in the proof of Lemma~\ref{lem:br-ends}; (4)
Birkhoff's theorem \cite[Chapter~I]{Herman83}, \cite[p.~41]{Fathi83}, in the formulation of
\cite[Theorem~5]{Labrousse12} \textup{(}see the remark after
Theorem~\ref{thm:br-birkhoff}\textup{)}. The prohibition of
Corollary~\ref{cor:br-prohibition} concerns regular meetings only; the meetings in\/ $\Sigma$
are treated in Section~\ref{sec:fold-passage}. The theorem does not assert that\/ $K$ contains
the whole region below\/ $\Gamma$, nor that a neighbourhood of\/ $\Gamma$ above it is free of
$K$; only the curves of \ref{br-B4} are obtained \textup{(}Figure~\ref{fig:barrier}\textup{)}.
\end{remark}
}{}
\IfFileExists{sections/46-two-tori.tex}{\section{Two exact tori}\label{sec:two-tori}

This section is independent of the rest of the paper. We prove that the intersection of two
closed exact Lagrangian submanifolds of the cotangent bundle of a two-dimensional torus cannot
be removed piece by piece, by pairs of small Hamiltonian moves which act independently near
the different pieces. The proof uses generating functions quadratic at infinity and one
external theorem, Theorem~\ref{thm:tt-dgi}. Letters have a local meaning in this section.

\subsection{Setting and statement}\label{ss:tt-setting}

Fix a lattice $\Lambda\subset\R^2$ (a discrete subgroup of rank two) and put
$\T^2_\Lambda=\R^2/\Lambda$,
\[
 X=T^*\T^2_\Lambda=\T^2_\Lambda\times\R^2,\qquad \pi:\R^2\times\R^2\to X
\]
the projection. For $\Lambda=\Z^2$ the space $X$ is $T^*\T^2$; a finite covering of
$T^*(\R^2/(\Z\times d\Z))$ is $X$ for a sublattice $\Lambda$ of $\Z\times d\Z$. The points of
$X$ and of $\R^2\times\R^2$ are written $\sigma=(q,p)$ or $z$. We use the Liouville form
$\lambda=p\cdot dq=p_1\,dq_1+p_2\,dq_2$ and $\omega=d\lambda=dp_1\wedge dq_1+dp_2\wedge dq_2$.
The norm $|\cdot|$ on $\R^k$ is Euclidean. The distance on $X$ is
$\dist(\pi(z),\pi(z'))=\min_{k\in\Lambda}|z-z'-(k,0)|$, and
$\dist(\sigma,A)=\inf_{\sigma'\in A}\dist(\sigma,\sigma')$ for $A\subset X$. For a smooth
function $\chi$ on $X$, $|d\chi(\sigma)|$ is the norm of its differential with respect to
the flat metric and $\|d\chi\|_\infty=\sup_\sigma|d\chi(\sigma)|$. The zero section is
$Z=\T^2_\Lambda\times\{0\}$. For $k\in\Lambda$ let $\tau_k(x,p)=(x+k,p)$.

\begin{definition}[Hamiltonians]\label{def:tt-ham}
Let $a\le b$. A \emph{Hamiltonian on $[a,b]$} is a function $H:[a,b]\times X\to\R$ which is
the restriction of a smooth function on $\R\times X$ and whose support is contained in
$[a,b]\times K$ for a compact set $K\subset X$. The Hamiltonian vector field $X_H(t,\cdot)$
is defined by $\iota_{X_H}\omega=-dH(t,\cdot)$; thus Hamilton's equations are
$\dot q=\partial_pH$, $\dot p=-\partial_qH$. The \emph{flow} $\varphi^H_{s,t}$,
$s,t\in[a,b]$, maps $z$ to the value at time $t$ of the solution which takes the value $z$
at time $s$.
\end{definition}

Since $X_H$ is smooth and vanishes outside $[a,b]\times K$, the solutions exist on $[a,b]$
and are unique \cite[Chapter~II]{Hartman02},
$\varphi^H_{s,t}$ is a diffeomorphism of $X$ which depends smoothly on $(s,t,z)$
\cite[Chapter~V]{Hartman02}, $\varphi^H_{s,s}=\id$,
$\varphi^H_{t,u}\circ\varphi^H_{s,t}=\varphi^H_{s,u}$, and $\varphi^H_{s,t}$ is the
identity on $X\setminus K$ (a constant curve in the open set $X\setminus K$ is a solution,
and solutions are unique). The function $\widetilde H=H\circ(\id\times\pi)$ on
$[a,b]\times\R^4$ is $\Lambda$-periodic in $q$; its flow $\widetilde\varphi^H_{s,t}$ commutes
with the translations $\tau_k$ and satisfies
$\pi\circ\widetilde\varphi^H_{s,t}=\varphi^H_{s,t}\circ\pi$. We put
\[
 K_1(H)=\sup\bigl\{\|D_zX_{\widetilde H}(t,z)\|:\ t\in[a,b],\ z\in\R^4\bigr\}<\infty .
\]
By Seeley's extension theorem \cite{Seeley64}, applied near $t=a$ and near $t=b$, a function
on $[a,b]\times X$ all of whose partial derivatives exist and are continuous up to $t=a,b$ is
the restriction of a smooth function on $\R\times X$; so the first condition of
Definition~\ref{def:tt-ham} only says that $H$ is smooth up to the ends of the interval.

A \emph{closed exact Lagrangian submanifold} of $X$ is a nonempty compact smooth embedded
surface $L\subset X$ without boundary such that $\omega|_L=0$ and $\lambda|_L=dg$ for a smooth
function $g$ on $L$. Every connected component of such an $L$ is again a closed exact
Lagrangian submanifold. The following theorem is the only external input of this section.

\begin{theorem}[external; {\cite[Theorem~B]{DGI16}}]\label{thm:tt-dgi}
Let $\T^2_{2\pi}=(\R/2\pi\Z)^2$, and let $T^*\T^2_{2\pi}=\T^2_{2\pi}\times\R^2$ carry the
Liouville form $p\cdot d\theta$. Every closed connected exact Lagrangian submanifold $L'$ of
$T^*\T^2_{2\pi}$ is a torus which is Hamiltonian isotopic to the zero section $Z'$: there is
a smooth function $H'$ on $[0,1]\times T^*\T^2_{2\pi}$ such that the solutions of Hamilton's
equations of\/ $H'$ with initial values on $Z'$ at $t=0$ exist for $0\le t\le1$, and the map
which sends the initial value to the value at $t=1$ maps $Z'$ onto $L'$.
\end{theorem}

We use \cite[Theorem~B]{DGI16} only in the form stated: a Hamiltonian isotopy is in
particular given by the flow of a time-dependent Hamiltonian, and nothing is assumed about
its support or its size. The sign convention for $X_H$ plays no role (replace $H'$ by
$-H'$). By Seeley's theorem we regard $H'$ as the restriction of a smooth function on
$\R\times T^*\T^2_{2\pi}$.

\begin{lemma}[normalization]\label{lem:tt-normal}
Let $L\subset X$ be a closed connected exact Lagrangian submanifold. Then there is a
Hamiltonian $H$ on $[0,1]$ in the sense of Definition~\textup{\ref{def:tt-ham}} such that
$\varphi^H_{0,1}(Z)=L$.
\end{lemma}

\begin{proof}
Let $\mathsf A$ be a linear automorphism of $\R^2$ with $\mathsf A(2\pi\Z^2)=\Lambda$, and let
$\Phi:T^*\T^2_{2\pi}\to X$, $\Phi(\theta,p)=(\mathsf A\theta,\mathsf A^{-T}p)$, where
$\mathsf A^{-T}$ is the inverse of the transposed map. It is a well defined diffeomorphism,
$\Phi(Z')=Z$, and
$\Phi^*(p\cdot dq)=(\mathsf A^{-T}p)\cdot\mathsf A\,d\theta=p\cdot d\theta$;
hence $\Phi^*\omega$ is the
standard form. Thus $L'=\Phi^{-1}(L)$ is a closed connected Lagrangian submanifold of
$T^*\T^2_{2\pi}$, and it is exact: if $\lambda|_L=dg$, then the restriction of
$p\cdot d\theta$ to $L'$ is $d(g\circ\Phi)$. Let $H'$ be given by
Theorem~\ref{thm:tt-dgi}. Since $\Phi$ preserves the symplectic forms, it maps the solutions
of Hamilton's equations of $H'$ to the solutions of Hamilton's equations of
$H''(t,\sigma)=H'(t,\Phi^{-1}(\sigma))$. Hence the solutions of the equations of $H''$ with
initial values on $Z$ exist on $[0,1]$ and their values at $t=1$ fill $L$.

Let $\gamma_z(t)$ be the solution of the equations of $H''$ with $\gamma_z(0)=z\in Z$. The map
$(t,z)\mapsto\gamma_z(t)$ is continuous on $[0,1]\times Z$ \cite[Chapter~V]{Hartman02}, so
its image $C$ is compact. Choose a smooth function $\varrho$ with compact support on $X$,
equal to one on an open neighbourhood $W$ of $C$, and put $H=\varrho H''$. Then $H$ is a
Hamiltonian on $[0,1]$ (with $K=\operatorname{supp}\varrho$), and $X_H=X_{H''}$ on
$[0,1]\times W$. Every curve $\gamma_z$ lies in $C\subset W$, hence solves the equations of
$H$; by uniqueness $\varphi^H_{0,t}(z)=\gamma_z(t)$. Thus $\varphi^H_{0,1}(Z)=L$.
\end{proof}

\begin{theorem}[two exact tori]\label{thm:tt-rigidity}
Let $A_-,A_+\subset X$ be nonempty compact sets. Let $\mathsf N$ be a finite \textup{(}possibly
empty\textup{)} set, and for $\nu\in\mathsf N$ let $V_\nu\subset U_\nu$ be open subsets of\/
$X$ such that $\overline V_\nu\subset U_\nu$, the closures $\overline U_\nu$ are compact and
pairwise disjoint, and
\[
 A_-\cap A_+\subset\bigcup_{\nu\in\mathsf N}V_\nu .
\]
Let $\chi_\nu:X\to[0,1]$ be smooth functions with $\chi_\nu=1$ on $V_\nu$ and
$\operatorname{supp}\chi_\nu\subset U_\nu$. Put
\[
 M=\max\bigl(1,\max_\nu\|d\chi_\nu\|_\infty\bigr),\qquad
 d_*=\inf\Bigl\{\max_\pm\dist(\sigma,A_\pm):\ \sigma\in X\setminus\bigcup_\nu V_\nu\Bigr\}
\]
\textup{(}$M=1$ if\/ $\mathsf N=\varnothing$\textup{)}. Then $0<d_*<\infty$.

Let $L_-,L_+\subset X$ be closed exact Lagrangian submanifolds and let $r\ge0$. For every
$\nu\in\mathsf N$ let $H^\nu_-,H^\nu_+$ be Hamiltonians on $[0,1]$ with the flows
$\varphi^\nu_{\pm,t}=\varphi^{H^\nu_\pm}_{0,t}$. Suppose that
\begin{equation}\label{eq:tt-near}
 \dist(\sigma,A_\pm)\le r\qquad\text{for all }\sigma\in L_\pm
 \text{ and all }\sigma\in\varphi^\nu_{\pm,t}(L_\pm),\ \nu\in\mathsf N,\ 0\le t\le1,
\end{equation}
for both signs, and put
$h=\max_\nu\sup_{0\le t\le1}\bigl(\|H^\nu_-(t,\cdot)\|_\infty+\|H^\nu_+(t,\cdot)\|_\infty\bigr)$
\textup{(}$h=0$ if\/ $\mathsf N=\varnothing$\textup{)}. If
\begin{equation}\label{eq:tt-cond}
 r+2Mh<d_*,
\end{equation}
in particular if\/ $r+4Mh<d_*$, then $\mathsf N\ne\varnothing$ and there is $\nu\in\mathsf N$
such that
\[
 \varphi^\nu_{-,1}(L_-)\cap\varphi^\nu_{+,1}(L_+)\cap V_\nu\ne\varnothing .
\]
In particular, if\/ $A_-\cap A_+=\varnothing$, there are no closed exact Lagrangian
submanifolds $L_\pm$ with $\dist(\sigma,A_\pm)\le r$ for $\sigma\in L_\pm$ and $r<d_*$.
\end{theorem}

\input{figures/fig-two-tori}

The configuration of the theorem is shown in Figure~\ref{fig:two-tori}. The moves with
different $\nu$ are independent of each other: they have only the initial
submanifolds $L_\pm$ in common, the sets in which they act may overlap, and nothing is assumed
about the size of the Hamiltonian isotopies which bring $L_\pm$ to the zero section
(Theorem~\ref{thm:tt-dgi}). The constants $M$ and $d_*$ depend only on $A_\pm$, $V_\nu$ and
$\chi_\nu$; the number $h$ is a bound for the sum of the two Hamiltonians at the same time.
The last assertion is the case $\mathsf N=\varnothing$, which is allowed exactly when
$A_-\cap A_+=\varnothing$; then $M=1$, $h=0$, and \eqref{eq:tt-near} concerns $L_\pm$ only.

\subsection{Generating functions}\label{ss:tt-gf}

\begin{definition}[generating functions]\label{def:tt-gf}
Let $N\ge0$. The class $\mathcal G_N$ consists of the smooth functions
$S:\R^2\times\R^N\to\R$, $(x,\xi)\mapsto S(x,\xi)$, such that
\begin{enumerate}[label=\textup{(\roman*)},leftmargin=*]
\item $S(x+k,\xi)=S(x,\xi)$ for $k\in\Lambda$;
\item $S(x,\xi)=B(\xi)+R(x,\xi)$, where $B$ is a nondegenerate quadratic form on $\R^N$ (for
$N=0$, $B=0$ on $\R^0$) and $R$ is bounded and has bounded first partial derivatives.
\end{enumerate}
$B$ is the \emph{quadratic part} and $R$ the \emph{remainder} of\/ $S$. The
\emph{fibre critical set} is $\Sigma_S=\{(x,\xi):\partial_\xi S(x,\xi)=0\}$, and $S$
\emph{generates} the set
\[
 L_S=\bigl\{\pi\bigl(x,\partial_xS(x,\xi)\bigr):\ (x,\xi)\in\Sigma_S\bigr\}\subset X .
\]
\end{definition}

By (i) the set $\{(x,\partial_xS(x,\xi)):(x,\xi)\in\Sigma_S\}$ is invariant under the
translations $\tau_k$, so it is equal to $\pi^{-1}(L_S)$. The function $S=0$ on
$\R^2\times\R^0$ belongs to $\mathcal G_0$ and generates the zero section $Z$.

\begin{lemma}[short Hamiltonians]\label{lem:tt-short}
Let $a<b$ and let $H$ be a smooth function on $\R\times X$ with support in $[a,b]\times K$,
$K\subset X$ compact; let $\varrho>0$ be such that $|p|\le\varrho$ for $(q,p)\in K$, and
suppose that $(b-a)K_1(H)\le\log\frac32$, where $K_1(H)$ is computed on $[a,b]$. Write
$\widetilde\varphi_t=\widetilde\varphi^H_{a,t}$, $t\in\R$.
\begin{enumerate}[label=\textup{(\alph*)},leftmargin=*]
\item For all $(t,Q,p)\in\R\times\R^2\times\R^2$ there is exactly one $x=\mathsf x(t,Q,p)$
in $\R^2$ such that the first component of\/ $\widetilde\varphi_t(x,p)$ is $Q$. The function
$\mathsf x$ is smooth, $\mathsf x(t,Q+k,p)=\mathsf x(t,Q,p)+k$ for $k\in\Lambda$, and
$\mathsf x(t,Q,p)=Q$ if\/ $t\le a$ or $|p|>\varrho$.
\item Let $(x(v),p(v))=\widetilde\varphi_v(x,p)$ and
\begin{gather*}
 I(t,x,p)=\int_a^t\bigl(p(v)\cdot\dot x(v)-\widetilde H(v,x(v),p(v))\bigr)\,dv,\\
 G(t,Q,p)=I(t,x,p)+p\cdot(x-Q),\qquad x=\mathsf x(t,Q,p).
\end{gather*}
Then $G$ is smooth on $\R\times\R^2\times\R^2$, $\Lambda$-periodic in $Q$, $G(t,Q,p)=0$ if\/
$t\le a$ or $|p|>\varrho$, and
\begin{equation}\label{eq:tt-dG}
 dG=(P-p)\cdot dQ+(x-Q)\cdot dp-\widetilde H(t,Q,P)\,dt,
\end{equation}
where $x=\mathsf x(t,Q,p)$ and $(Q,P)=\widetilde\varphi_t(x,p)$.
\item $G$, $\partial_QG$ and $\partial_pG$ are bounded on $\R\times\R^2\times\R^2$, and
$|\partial_tG(t,Q,p)|\le\|H(t,\cdot)\|_\infty$.
\end{enumerate}
\end{lemma}

\begin{proof}
(a) Since $X_{\widetilde H}=0$ for $t\notin[a,b]$, $\widetilde\varphi_t=\id$ for $t\le a$
and $\widetilde\varphi_t=\widetilde\varphi_b$ for $t\ge b$. For $z\in\R^4$ the matrix
$Y(t)=D\widetilde\varphi_t(z)$ solves $\dot Y=A(t)Y$, $Y(a)=I$, with
$A(t)=D_zX_{\widetilde H}(t,\widetilde\varphi_t(z))$ \cite[Chapter~V]{Hartman02}, and
$\|A(t)\|\le K_1(H)$ for $t\in[a,b]$, $A(t)=0$ otherwise. For $t\ge a$ we have
$\|Y(t)-I\|\le\int_a^t\|A(v)\|\,(1+\|Y(v)-I\|)\,dv$, hence by Gronwall's inequality
$1+\|Y(t)-I\|\le\exp\int_a^t\|A\|\le e^{(b-a)K_1(H)}\le\frac32$. Thus
\begin{equation}\label{eq:tt-near-id}
 \|D\widetilde\varphi_t(z)-I\|\le\tfrac12\qquad(t\in\R,\ z\in\R^4).
\end{equation}
Write $\widetilde\varphi_t(x,p)=(x+\alpha(t,x,p),\,p+\gamma(t,x,p))$. By
\eqref{eq:tt-near-id}, $\|\partial_x\alpha\|\le\frac12$. For fixed $(t,Q,p)$ the map
$x\mapsto Q-\alpha(t,x,p)$ is a contraction of $\R^2$ with constant $\frac12$, so it has
exactly one fixed point $\mathsf x(t,Q,p)$; these are exactly the points $x$ with
$x+\alpha(t,x,p)=Q$. The derivative $I+\partial_x\alpha$ of $x\mapsto x+\alpha(t,x,p)$ is
invertible, so by the implicit function theorem the equation $x+\alpha(t,x,p)=Q$ has near
every solution a smooth local solution $x(t,Q,p)$; by uniqueness it coincides with
$\mathsf x$, which is therefore smooth. Since $\widetilde\varphi_t$ commutes with $\tau_k$,
$\alpha$ is $\Lambda$-periodic in $x$, and $\mathsf x(t,Q,p)+k$ solves the equation for $Q+k$.
If $t\le a$, then $\alpha=0$. If $|p|>\varrho$, the point $(x,p)$ lies outside the closed set
$\pi^{-1}(K)$, where $X_{\widetilde H}=0$, so it is fixed by $\widetilde\varphi_t$ and
$\alpha(t,x,p)=0$. In both cases $\mathsf x(t,Q,p)=Q$.

(b) $I$ is smooth in $(t,x,p)$ because $\widetilde\varphi_v(x,p)$ is smooth in $(v,x,p)$.
Write $(X,P)(t,x,p)=\widetilde\varphi_t(x,p)$. Let $c$ be one of the coordinates of $(x,p)$.
Differentiating under the integral and using Hamilton's equations
$\dot x=\partial_p\widetilde H$, $\dot p=-\partial_q\widetilde H$ and
$\partial_c\dot x=\partial_v\partial_cx$, we get
\[
 \partial_cI=\int_a^t\bigl(\partial_cp\cdot\dot x+p\cdot\partial_c\dot x
 -\partial_q\widetilde H\cdot\partial_cx-\partial_p\widetilde H\cdot\partial_cp\bigr)\,dv
 =\int_a^t\partial_v\bigl(p\cdot\partial_cx\bigr)\,dv
 =P\cdot\partial_cX-p\cdot\partial_cx ,
\]
since $x(a)=x$. Also $\partial_tI=P\cdot\partial_tX-\widetilde H(t,X,P)$. Hence, as a
$1$-form in $(t,x,p)$,
\begin{equation}\label{eq:tt-dI}
 dI=P\cdot dX-p\cdot dx-\widetilde H(t,X,P)\,dt .
\end{equation}
Substitute $x=\mathsf x(t,Q,p)$. Then $X(t,\mathsf x(t,Q,p),p)=Q$ identically, so $dX$
becomes $dQ$, and
\[
 dG=P\cdot dQ-p\cdot d\mathsf x-\widetilde H\,dt+(\mathsf x-Q)\cdot dp+p\cdot d\mathsf x
 -p\cdot dQ ,
\]
which is \eqref{eq:tt-dG}. $G$ is smooth as a composition of smooth maps. If $x$ is replaced
by $x+k$, $k\in\Lambda$, the trajectory is translated by $(k,0)$, $\dot x$ and $p(v)$ do not
change and $\widetilde H$ is periodic; so $I(t,x+k,p)=I(t,x,p)$, and with (a)
$G(t,Q+k,p)=I(t,\mathsf x+k,p)+p\cdot(\mathsf x-Q)=G(t,Q,p)$. If $t\le a$ or $|p|>\varrho$,
the trajectory is constant, $\widetilde H$ vanishes along it for $t\le a$ and for
$|p|>\varrho$, and $\mathsf x=Q$; so $G=0$.

(c) By \eqref{eq:tt-dG}, $\partial_QG=P-p=\gamma$ and $\partial_pG=\mathsf x-Q=-\alpha$
evaluated at $(t,\mathsf x,p)$, and $\partial_tG=-\widetilde H(t,Q,P)$. The functions
$\alpha,\gamma$ are continuous, $\Lambda$-periodic in $x$, vanish for $|p|>\varrho$ and do not
depend on $t$ outside $[a,b]$; hence they are bounded. The same argument applies to $G$,
which does not depend on $t$ for $t\ge b$ because $\partial_tG=0$ there.
\end{proof}

\begin{lemma}[composition]\label{lem:tt-compose}
Let $S\in\mathcal G_N$ generate $L\subset X$, with quadratic part $B$ and remainder $R$. Let
$H$, $a$, $b$ and $G$ be as in Lemma~\textup{\ref{lem:tt-short}}. For $t\in\R$ put
\[
 S_t(Q;\xi,y,p)=S(Q+y,\xi)-p\cdot y+G(t,Q,p),\qquad (Q,\xi,y,p)\in
 \R^2\times\R^N\times\R^2\times\R^2 .
\]
Then $S_t\in\mathcal G_{N+4}$, with the quadratic part $B(\xi)-p\cdot y$ and the remainder
$R(Q+y,\xi)+G(t,Q,p)$, and $S_t$ generates $\varphi^H_{a,t}(L)$.
\end{lemma}

\begin{proof}
$S_t$ is smooth. It is $\Lambda$-periodic in $Q$ for fixed $(\xi,y,p)$, because $S$ is
periodic in $x$ and $G$ in $Q$. The form $B(\xi)-p\cdot y$ is nondegenerate, since $B$ and
the form $-p\cdot y$ on $\R^2\times\R^2$ are. The remainder is bounded with bounded first
derivatives by Definition~\ref{def:tt-gf} and Lemma~\ref{lem:tt-short}(c).

Let $(Q;\xi,y,p)\in\Sigma_{S_t}$. By \eqref{eq:tt-dG}, the equations
$\partial_\xi S_t=0$, $\partial_yS_t=0$, $\partial_pS_t=0$ read
\[
 \partial_\xi S(Q+y,\xi)=0,\qquad \partial_xS(Q+y,\xi)=p,\qquad y=\mathsf x(t,Q,p)-Q .
\]
Thus $x:=Q+y=\mathsf x(t,Q,p)$, $(x,\xi)\in\Sigma_S$ and $(x,p)=(x,\partial_xS(x,\xi))\in
\pi^{-1}(L)$. Let $(Q',P)=\widetilde\varphi^H_{a,t}(x,p)$; by the definition of $\mathsf x$,
$Q'=Q$. By \eqref{eq:tt-dG}, $\partial_QS_t=\partial_xS(Q+y,\xi)+\partial_QG=p+(P-p)=P$.
Hence $(Q,\partial_QS_t)=\widetilde\varphi^H_{a,t}(x,p)$, and its projection lies in
$\varphi^H_{a,t}(L)$.

Conversely, let $w\in\varphi^H_{a,t}(L)$. Then $w=\varphi^H_{a,t}(\pi(x,p))$ for some
$(x,p)\in\pi^{-1}(L)$, and by the remark after Definition~\ref{def:tt-gf} there is $\xi$
with $(x,\xi)\in\Sigma_S$ and $p=\partial_xS(x,\xi)$. Let
$(Q,P)=\widetilde\varphi^H_{a,t}(x,p)$ and $y=x-Q$. Then $x=\mathsf x(t,Q,p)$, so the three
equations above hold, $(Q;\xi,y,p)\in\Sigma_{S_t}$, and $\partial_QS_t=P$ as before. Thus
$w=\pi(Q,P)\in L_{S_t}$.
\end{proof}

We fix once and for all a smooth function $\beta:\R\to[0,1]$ such that $\beta=0$ outside
$(\frac18,\frac78)$ and $\beta=1$ on $[\frac14,\frac34]$, and we put
$c_\beta=\int_0^1\beta\in[\frac12,\frac34]$. Let $\widetilde\beta$ be the $1$-periodic
function equal to $\beta$ on $[0,1]$; it is smooth. For an integer $m\ge1$ let
\[
 \theta_m(t)=\frac1{m\,c_\beta}\int_0^{mt}\widetilde\beta(s)\,ds,\qquad t\in[0,1].
\]
Then $\theta_m$ is smooth and nondecreasing, $\theta_m(j/m)=j/m$ for $0\le j\le m$,
$0\le\theta_m'\le1/c_\beta\le2$, and $\theta_m'$ vanishes on a neighbourhood of each point
$j/m$ (relative to $[0,1]$). In particular $\theta_m(0)=0$ and $\theta_m(1)=1$.

\begin{lemma}[generating functions along an isotopy]\label{lem:tt-isotopy}
Let $H$ be a Hamiltonian on $[0,1]$, and let $m\ge1$ be an integer with
$2K_1(H)\le m\log\frac32$. Let $S^0\in\mathcal G_N$ generate $L\subset X$, with quadratic part
$B^0$ and remainder $R^0$. Write $\eta=(y_1,p_1,\dots,y_m,p_m)\in(\R^2\times\R^2)^m$. Then
there are smooth functions $G_1,\dots,G_m$ on $\R\times\R^2\times\R^2$ such that the function
\begin{equation}\label{eq:tt-Sm}
 S(t;x,\xi,\eta)=S^0(x+y_1+\dots+y_m,\xi)
 +\sum_{j=1}^m\Bigl(G_j\bigl(t,\,x+y_{j+1}+\dots+y_m,\,p_j\bigr)-p_j\cdot y_j\Bigr),
\end{equation}
$t\in[0,1]$, has the following properties.
\begin{enumerate}[label=\textup{(\alph*)},leftmargin=*]
\item For every $t$, $S(t;\cdot)\in\mathcal G_{N+4m}$ with the quadratic part
$B^0(\xi)-\sum_jp_j\cdot y_j$; the remainder and its first derivatives in $(x,\xi,\eta)$ are
bounded uniformly in $t\in[0,1]$.
\item $S(t;\cdot)$ generates $\varphi^H_{0,\theta_m(t)}(L)$.
\item $S(0;x,\xi,\eta)=S^0(x+y_1+\dots+y_m,\xi)-\sum_jp_j\cdot y_j$.
\item $|\partial_tS(t;x,\xi,\eta)|\le2\|H(\theta_m(t),\cdot)\|_\infty$ for all arguments.
\end{enumerate}
If\/ $H=0$, then $G_j=0$ and $S(t;\cdot)$ is the function in \textup{(c)} for every $t$.
\end{lemma}

The current addition $G_k$ is read with the base argument shifted by the sum
$y_{k+1}+\dots+y_m$ of the free variables of the later steps; this is the only place where
the time enters \eqref{eq:tt-Sm} on the $k$-th subinterval.

\begin{proof}
Put $\theta=\theta_m$, $a_j=(j-1)/m$, $b_j=j/m$, and let $\widehat H$ be a smooth function on
$\R\times X$ which extends $H$. Define $H_j(t,z)=\theta'(t)\widehat H(\theta(t),z)$ for
$t\in[a_j,b_j]$ and $H_j(t,z)=0$ otherwise. Since $\theta'$ vanishes near $a_j$ and $b_j$,
$H_j$ is smooth on $\R\times X$. For $t\in[a_j,b_j]$ we have $\theta(t)\in[a_j,b_j]$, so the
support of $H_j$ lies in $[a_j,b_j]\times K$, where $K$ is the compact set of
Definition~\ref{def:tt-ham} for $H$; moreover $K_1(H_j)\le2K_1(H)$ and
$(b_j-a_j)K_1(H_j)\le2K_1(H)/m\le\log\frac32$. Let $G_j$ be the function of
Lemma~\ref{lem:tt-short} for $H_j$ on $[a_j,b_j]$.

(a), (c) and the case $H=0$. $S(t;\cdot)$ is smooth in $(t,x,\xi,\eta)$ and periodic in $x$.
Its remainder is $R^0(x+\sum_jy_j,\xi)+\sum_jG_j(t,x+y_{j+1}+\dots+y_m,p_j)$, which is
bounded with bounded first derivatives in $(x,\xi,\eta)$, uniformly in $t$, by
Lemma~\ref{lem:tt-short}(c). The quadratic part is nondegenerate as in
Lemma~\ref{lem:tt-compose}. Since $0\le a_j$, $G_j(0,\cdot)=0$ by
Lemma~\ref{lem:tt-short}(b); this gives (c). If $H=0$, all $H_j$ vanish, the flows are the
identity, $\mathsf x(t,Q,p)=Q$ and $G_j=0$.

(b) For $0\le k\le m$ and $t\in[0,1]$ let $S_k(t;x,\xi,y_1,p_1,\dots,y_k,p_k)$ be given by
\eqref{eq:tt-Sm} with $m$ replaced by $k$ (so $S_0=S^0$ and $S_m=S$). Directly from the
formula,
\[
 S_k(t;Q,\xi,y_1,\dots,p_{k-1},y_k,p_k)
 =S_{k-1}(t;Q+y_k,\xi,y_1,\dots,p_{k-1})-p_k\cdot y_k+G_k(t,Q,p_k),
\]
because the base argument of $G_j$, $j<k$, in $S_{k-1}(t;Q+y_k,\dots)$ is
$Q+y_k+y_{j+1}+\dots+y_{k-1}$. By Lemma~\ref{lem:tt-compose} and induction on $k$, $S(t;\cdot)$
generates $\Phi_t(L)$, where
$\Phi_t=\varphi^{H_m}_{a_m,t}\circ\dots\circ\varphi^{H_1}_{a_1,t}$. For $s\in[a_j,b_j]$ the
curve $s\mapsto\varphi^H_{a_j,\theta(s)}(z)$ starts at $z$ (as $\theta(a_j)=a_j$) and has the
velocity $\theta'(s)X_H(\theta(s),\cdot)=X_{H_j}(s,\cdot)$; hence
$\varphi^{H_j}_{a_j,s}=\varphi^H_{a_j,\theta(s)}$. Let $t\in[a_k,b_k]$. Since $H_j$ vanishes
for times outside $[a_j,b_j]$, $\varphi^{H_j}_{a_j,t}=\varphi^{H_j}_{a_j,b_j}=
\varphi^H_{a_j,b_j}$ for $j<k$ and $\varphi^{H_j}_{a_j,t}=\id$ for $j>k$. Therefore
$\Phi_t=\varphi^H_{a_k,\theta(t)}\circ\varphi^H_{a_{k-1},a_k}\circ\dots\circ
\varphi^H_{a_1,a_2}=\varphi^H_{0,\theta(t)}$.

(d) By Lemma~\ref{lem:tt-short}(c), $|\partial_tS(t;\cdot)|\le\sum_j\|H_j(t,\cdot)\|_\infty$.
For each $t$ at most one $H_j(t,\cdot)$ is not zero, because $\theta'(j/m)=0$; and
$\|H_j(t,\cdot)\|_\infty\le\theta'(t)\|H(\theta(t),\cdot)\|_\infty\le
2\|H(\theta(t),\cdot)\|_\infty$.
\end{proof}

\subsection{A critical point}\label{ss:tt-critical}

The following lemma is the simplest case of the theorem of Conley and Zehnder
\cite{ConleyZehnder83}, Chaperon \cite{Chaperon84} and Laudenbach and Sikorav
\cite{LaudenbachSikorav85} on critical points of functions quadratic at infinity; we only
need one critical point and give the proof.

\begin{lemma}[critical point]\label{lem:tt-critical}
Let $n\ge0$ and let $F:\R^2\times\R^n\to\R$ be a smooth function, $\Lambda$-periodic in the
first variable, of the form $F(q,z)=B(z)+R(q,z)$, where $B$ is a nondegenerate quadratic form
on $\R^n$ and $R$ and its gradient are bounded. Then $F$ has a critical point.
\end{lemma}

\begin{proof}
After a linear change of $z$ we may assume that $z=(u,w)\in\R^{n_+}\times\R^{n_-}$ and
$B(z)=|u|^2-|w|^2$; the new remainder and its gradient are still bounded. Let $|R|\le C$ and
$|\nabla R|\le C'$, with $C\ge1$. Suppose that $F$ has no critical point. We have
$|\nabla F(q,z)|\ge|\nabla_zB(z)|-C'=2|z|-C'\ge1$ for $|z|\ge C'+1$. The set
$\{(q,z):|z|\le C'+1\}$ is the union of the translates by $\Lambda$ of a compact set, and
$|\nabla F|$ is continuous, positive and periodic in $q$; hence it has a positive lower bound
there. Thus $|\nabla F|\ge c$ on $\R^2\times\R^n$ for some $c\in(0,1]$.

Let $\kappa:\R\to[0,1]$ be smooth, $\kappa=0$ on $(-\infty,-C-2]$ and $\kappa=1$ on
$[-C-1,\infty)$, and consider the vector field
\[
 \mathcal Y=-\kappa(F)\,\frac{\nabla F}{|\nabla F|^2}.
\]
It is smooth and $|\mathcal Y|\le1/c$. Hence its flow $\Psi_s$ is defined for all $s\in\R$: a
solution on a bounded interval stays in a bounded set, so it can be continued
\cite[Chapter~II]{Hartman02}. Along a solution $\frac{d}{ds}F(\Psi_s(\cdot))=-\kappa(F)\le0$,
and the derivative is $-1$ as long as $F\ge-C-1$. Let $q_0\in\R^2$, choose $R_0>0$ with
$R_0^2=2C+3$, and let $s_*=2C+2$. Consider the points $\delta(w)=(q_0,0,w)$, $|w|\le R_0$.
\begin{enumerate}[label=\textup{(\roman*)},leftmargin=*]
\item If\/ $|w|=R_0$, then $F(\delta(w))\le-R_0^2+C<-C-2$. The vector field vanishes on the
open set $\{F<-C-2\}$, so $\Psi_s(\delta(w))=\delta(w)$ for all $s$.
\item For every $w$ with $|w|\le R_0$, $F(\Psi_{s_*}(\delta(w)))<-C-1$. Indeed
$F(\delta(w))\le C$; if $F(\Psi_s(\delta(w)))\ge-C-1$ for all $s\in[0,s_*]$, then
$F(\Psi_{s_*}(\delta(w)))=F(\delta(w))-s_*\le-C-2$, which is absurd; so $F<-C-1$ at some
$s\le s_*$, and $F$ does not increase along the solution.
\end{enumerate}
Let $g(w)$ be the $w$-component of\/ $\Psi_{s_*}(\delta(w))$. The map $g$ is continuous on
the closed ball $\overline{\mathbb B}=\{|w|\le R_0\}$ and, by (i), equal to the identity on
its boundary. We claim that $g(w_0)=0$ for some $w_0$. If\/ $n_-=0$, this is trivial. If\/
$n_-\ge1$ and $g$ has no zero, then $w\mapsto R_0\,g(w)/|g(w)|$ is a retraction of\/
$\overline{\mathbb B}$ onto its boundary sphere, which does not exist
\cite[\S2.1]{Hatcher02}. Let $\Psi_{s_*}(\delta(w_0))=(q',u',0)$. Then
$F(q',u',0)=|u'|^2+R(q',u',0)\ge-C$, in contradiction with (ii).
\end{proof}

\subsection{Proof of Theorem~\ref{thm:tt-rigidity}}\label{ss:tt-proof}

\emph{Step 0: the constants.} $X\setminus\bigcup_\nu V_\nu$ is not empty, since $X$ is not
compact and the sets $\overline U_\nu$ are; so $d_*<\infty$. Suppose $d_*=0$. Then there are
$\sigma_k\notin\bigcup_\nu V_\nu$ with $\dist(\sigma_k,A_\pm)\to0$ for both signs. They lie in
the $1$-neighbourhood of the compact set $A_-$ for large $k$, so a subsequence converges to
some $\sigma$. The complement of $\bigcup_\nu V_\nu$ is closed and $A_\pm$ are closed, so
$\sigma\in(A_-\cap A_+)\setminus\bigcup_\nu V_\nu$, which contradicts the hypothesis. Thus
$d_*>0$. The number $h$ is finite, since $\|H^\nu_\pm(t,\cdot)\|_\infty$ is bounded on
$[0,1]$.

Let $L'_\pm$ be connected components of $L_\pm$. They are closed connected exact Lagrangian
submanifolds, \eqref{eq:tt-near} holds for them, and the conclusion for $L'_\pm$ implies the
conclusion for $L_\pm$. So we assume from now on that $L_-$ and $L_+$ are connected.

\emph{Step 1: generating functions of $L_\pm$.} By Lemma~\ref{lem:tt-normal} there are
Hamiltonians $H^0_\pm$ on $[0,1]$ with $\varphi^{H^0_\pm}_{0,1}(Z)=L_\pm$. Apply
Lemma~\ref{lem:tt-isotopy} to $H^0_\pm$, the function $0\in\mathcal G_0$ (which generates $Z$)
and an integer $m_0$ with $2K_1(H^0_\pm)\le m_0\log\frac32$, and evaluate at $t=1$. Since
$\theta_{m_0}(1)=1$, we obtain $S^0_\pm\in\mathcal G_{N_\pm}$, $N_\pm=4m_0$, which generate
$L_\pm$. Let $B^0_\pm$ be their quadratic parts. Nothing is assumed about the size of
$H^0_\pm$, and $m_0$ may be large.

\emph{Step 2: the moves.} Fix an integer $m\ge1$ with $2K_1(H^\nu_\pm)\le m\log\frac32$ for
all $\nu$ and both signs, and put $\theta=\theta_m$. The variables of the generating
functions are $x\in\R^2$ and $\zeta_\pm=(\xi_\pm,\eta_\pm)\in\R^{N_\pm}\times\R^{4m}
=\R^{D_\pm}$, with $\eta_\pm=(y^\pm_1,p^\pm_1,\dots,y^\pm_m,p^\pm_m)$. Let
\[
 S^\flat_\pm(x,\zeta_\pm)=S^0_\pm\bigl(x+y^\pm_1+\dots+y^\pm_m,\xi_\pm\bigr)
 -\sum_{j=1}^mp^\pm_j\cdot y^\pm_j .
\]
By Lemma~\ref{lem:tt-isotopy} for $H=0$, $S^\flat_\pm$ generates $L_\pm$. For $\nu\in\mathsf N$
let $S^\nu_\pm(t;x,\zeta_\pm)$, $t\in[0,1]$, be the functions of Lemma~\ref{lem:tt-isotopy}
for $H^\nu_\pm$, $S^0_\pm$ and $m$. Then:
\begin{enumerate}[label=\textup{(\arabic*)},leftmargin=*]
\item $S^\nu_\pm(t;\cdot)\in\mathcal G_{D_\pm}$ has the quadratic part
$B_\pm(\zeta_\pm)=B^0_\pm(\xi_\pm)-\sum_jp^\pm_j\cdot y^\pm_j$, which does not depend on
$\nu$ and $t$; the remainders $R^\nu_\pm(t;\cdot)$ and their first derivatives in
$(x,\zeta_\pm)$ are bounded by a constant $C_0$ independent of $\nu$, $t$ and the sign
\textup{(}$\mathsf N$ is finite\textup{)}; the remainder of $S^\flat_\pm$ is also bounded by
$C_0$ together with its first derivatives;
\item $S^\nu_\pm(t;\cdot)$ generates $\varphi^\nu_{\pm,\theta(t)}(L_\pm)$;
\item $S^\nu_\pm(0;\cdot)=S^\flat_\pm$ for every $\nu$;
\item for all $t$, $x$, $x'$, $\zeta_-$, $\zeta_+$,
\begin{equation}\label{eq:tt-dt}
 |\partial_tS^\nu_-(t;x,\zeta_-)|+|\partial_tS^\nu_+(t;x',\zeta_+)|
 \le2\bigl(\|H^\nu_-(\theta(t),\cdot)\|_\infty+\|H^\nu_+(\theta(t),\cdot)\|_\infty\bigr)
 \le2h .
\end{equation}
\end{enumerate}
In \eqref{eq:tt-dt} it is essential that the two signs use the same partition and the same
reparametrization $\theta$: the two Hamiltonians are evaluated at the same time $\theta(t)$.

\emph{Step 3: one function for all $\nu$.} For $\sigma\in X$ and $(x,\zeta_\pm)$ put
\[
 T_\pm(\sigma;x,\zeta_\pm)=
 \begin{cases}
 S^\nu_\pm\bigl(\chi_\nu(\sigma);x,\zeta_\pm\bigr), & \sigma\in U_\nu,\ \nu\in\mathsf N,\\
 S^\flat_\pm(x,\zeta_\pm), & \sigma\notin\bigcup_\nu U_\nu .
 \end{cases}
\]
The sets $U_\nu$ are pairwise disjoint, so this is well defined. The set
$\operatorname{supp}\chi_\nu$ is closed in $X$ and contained in the compact set
$\overline U_\nu$, hence compact; so $X$ is covered by the open sets $U_\nu$ and
$X\setminus\bigcup_\nu\operatorname{supp}\chi_\nu$. On the first, $T_\pm$ is smooth in
$(\sigma,x,\zeta_\pm)$; on the second, $T_\pm=S^\flat_\pm$ by (3). Hence $T_\pm$ is smooth,
and
\[
 \partial_\sigma T_\pm(\sigma;x,\zeta_\pm)=\partial_tS^\nu_\pm\bigl(\chi_\nu(\sigma);
 x,\zeta_\pm\bigr)\,d\chi_\nu(\sigma)\quad(\sigma\in U_\nu),\qquad
 \partial_\sigma T_\pm=0\quad\Bigl(\sigma\notin\bigcup_\nu\operatorname{supp}\chi_\nu\Bigr).
\]
By \eqref{eq:tt-dt}, for all $\sigma$, $x$, $x'$, $\zeta_-$, $\zeta_+$,
\begin{equation}\label{eq:tt-dsigma}
 |\partial_\sigma T_-(\sigma;x,\zeta_-)|+|\partial_\sigma T_+(\sigma;x',\zeta_+)|\le2Mh .
\end{equation}
Here $\partial_\sigma$ is the derivative in $\sigma=(q,p)$ computed on the lift, a vector in
$\R^4$. For every $\sigma$, $T_\pm(\sigma;\cdot)$ is one of the functions $S^\nu_\pm(\tau;\cdot)$
with $\tau=\chi_\nu(\sigma)$, or $S^\flat_\pm$; by (2) and \eqref{eq:tt-near} it generates a
set all of whose points are at distance at most $r$ from $A_\pm$.

On $\R^2\times\R^2\times\R^2\times\R^{D_-}\times\R^{D_+}$ consider
\[
 \mathcal S(q,p,y,\zeta_-,\zeta_+)=T_-(\sigma;q,\zeta_-)-T_+(\sigma;q+y,\zeta_+)+p\cdot y,
 \qquad\sigma=\pi(q,p).
\]
The point of $X$ is at the same time the parameter and a variable. $\mathcal S$ is smooth and
$\Lambda$-periodic in $q$ (both $\sigma$ and the periodicity of $T_\pm$ in $x$ are used).

\emph{Step 4: a critical point exists.} By (1), $\mathcal S(q,z)=B(z)+R(q,z)$ with
$z=(p,y,\zeta_-,\zeta_+)$,
\[
 B(z)=B_-(\zeta_-)-B_+(\zeta_+)+p\cdot y,\qquad
 R=R_-(\sigma;q,\zeta_-)-R_+(\sigma;q+y,\zeta_+),
\]
where $R_\pm(\sigma;\cdot)$ is the remainder of $T_\pm(\sigma;\cdot)$. The form $B$ is
nondegenerate, being the sum of nondegenerate forms in disjoint groups of variables. By (1),
$|R|\le2C_0$ and the derivatives of $R$ in $(x,\zeta_\pm)$ are bounded; the derivatives of
$R_\pm$ in $\sigma$ are those of $T_\pm$ and are bounded by \eqref{eq:tt-dsigma}. Hence $R$ and
$\nabla R$ are bounded, and Lemma~\ref{lem:tt-critical} gives a critical point
$(q,p,y,\zeta_-,\zeta_+)$ of $\mathcal S$. Put $\sigma=\pi(q,p)$.

\emph{Step 5: the critical point equations.} Write
\begin{gather*}
 P_-=\partial_xT_-(\sigma;q,\zeta_-),\qquad P_+=\partial_xT_+(\sigma;q+y,\zeta_+),\\
 E=(E_q,E_p)=\partial_\sigma T_-(\sigma;q,\zeta_-)-\partial_\sigma T_+(\sigma;q+y,\zeta_+),
\end{gather*}
where $E_q,E_p\in\R^2$ are the derivatives in $\sigma_q$ and $\sigma_p$. Since $q$ enters
both as the base argument and through $\sigma$, and $p$ enters through $\sigma$ and through
$p\cdot y$, the equations $\partial\mathcal S=0$ are
\begin{align*}
 &\partial_{\zeta_-}:\ \partial_\zeta T_-(\sigma;q,\zeta_-)=0, &
 &\partial_{\zeta_+}:\ \partial_\zeta T_+(\sigma;q+y,\zeta_+)=0,\\
 &\partial_y:\ -P_++p=0, &
 &\partial_p:\ E_p+y=0,\\
 &\partial_q:\ P_--P_++E_q=0 .
\end{align*}
So $P_+=p$, $y=-E_p$, $P_--p=-E_q$. If $\sigma\in U_\nu$, put $\tau=\chi_\nu(\sigma)$, so
that $T_\pm(\sigma;\cdot)=S^\nu_\pm(\tau;\cdot)$; otherwise $T_\pm(\sigma;\cdot)=S^\flat_\pm$.
The equations in $\zeta_\pm$ say that $(q,\zeta_-)$ and $(q+y,\zeta_+)$ are fibre critical, so
\[
 z_-=\pi(q,P_-)\in\varphi^\nu_{-,\theta(\tau)}(L_-),\qquad
 z_+=\pi(q+y,P_+)\in\varphi^\nu_{+,\theta(\tau)}(L_+)
\]
(or $z_\pm\in L_\pm$ in the second case): the two points of the moved submanifolds with the
parameter frozen at $\sigma$. By \eqref{eq:tt-dsigma}, $|E|\le2Mh$, hence
\begin{gather*}
 \dist(z_-,\sigma)\le|(q,P_-)-(q,p)|=|E_q|\le2Mh,\\
 \dist(z_+,\sigma)\le|(q+y,P_+)-(q,p)|=|E_p|\le2Mh .
\end{gather*}
By \eqref{eq:tt-near}, $\dist(z_\pm,A_\pm)\le r$, and therefore
$\dist(\sigma,A_\pm)\le r+2Mh<d_*$ for both signs, by \eqref{eq:tt-cond}. By the definition
of $d_*$, $\sigma\in\bigcup_\nu V_\nu$. In particular $\mathsf N\ne\varnothing$; if\/
$\mathsf N=\varnothing$ we have reached a contradiction, which proves the last assertion of
the theorem. Let $\sigma\in V_\nu$. Since $V_\nu$ is open and $\chi_\nu=1$ on $V_\nu$, we have
$\tau=\chi_\nu(\sigma)=1$ and $d\chi_\nu(\sigma)=0$, hence $\partial_\sigma T_\pm=0$ at
$\sigma$ and $E=0$. Then $y=0$ and $P_-=P_+=p$, that is, $z_-=z_+=\sigma$, and
$z_\pm\in\varphi^\nu_{\pm,\theta(1)}(L_\pm)=\varphi^\nu_{\pm,1}(L_\pm)$. Thus
$\sigma\in\varphi^\nu_{-,1}(L_-)\cap\varphi^\nu_{+,1}(L_+)\cap V_\nu$. \qed

\begin{remark}[the constant]\label{rem:tt-constant}
The proof uses \eqref{eq:tt-cond}; the condition $r+4Mh<d_*$ implies it with a margin. The
constant $2Mh$ comes only from the derivatives of $T_\pm$ in the parameter $\sigma$, which
displace the two points $z_\pm$ from $\sigma$ in the directions of $p$ and $q$ respectively.
The number of steps $m_0$, $m$, the dimensions $D_\pm$ and the bounds $C_0$ for the remainders
depend on the derivatives of all the Hamiltonians, but they do not enter the conclusion.
\end{remark}

\begin{remark}[use in Section~\ref{sec:fold-passage}]\label{rem:tt-use}
In Section~\ref{sec:fold-passage} the theorem is applied on a finite covering of the base
$\R^2/(\Z\times d\Z)$ of the reduced section of a fold, that is, for a sublattice $\Lambda$ of
$\Z\times d\Z$, with the flat metric of the coordinates of the section. The sets $A_-$ and
$A_+$ are the suspensions of the barrier on the past and the future side, lifted to the
covering, after the common translation which makes them exact. The finitely many pieces of
$A_-\cap A_+$ given by the covering determine the sets $V_\nu\subset U_\nu$ and the functions
$\chi_\nu$, hence $M$ and $d_*$, before anything else is chosen. Then $L_\pm$ are smooth exact
approximations of $A_\pm$ at distance at most $r$, and for each $\nu$ a pair of moves is
constructed which keeps the moved submanifolds within $r$ of $A_\pm$, has $r+4Mh<d_*$, and
after which the moved submanifolds do not meet in $\overline U_\nu$. This contradicts
Theorem~\ref{thm:tt-rigidity}. Connectedness of the lifts is not needed for this application,
by Step~0 of the proof.
\end{remark}
}{}
\IfFileExists{sections/47-fold-passage.tex}{\section{The passage of a fold}\label{sec:fold-passage}

In this section we prove that the anchors at the two ends of a fold form a transfer pair,
under the exclusion hypotheses of Section~\ref{ss:fx-meet} and one further hypothesis
\ref{M5} on the singularities of the label maps (Theorem~\ref{thm:fp-transfer}). The proof
is by contradiction. If the anchors do not form a transfer pair, Theorem~\ref{thm:br-barrier}
gives a barrier: an invariant Lipschitz circle\/ $\Gamma$ of the fold ring with a one-sided
prohibition for the meetings. Its two suspensions are Lipschitz Lagrangian tori in
$T^*\T^2_d$ which become exact after one common translation
\textup{(}Proposition~\ref{prop:fx-suspension}\textup{)}. We show that on a finite covering
their intersection splits into finitely many pieces with disjoint neighbourhoods, and that
near every piece the two tori can be separated by two small Hamiltonian moves, one for each
torus: the past torus is moved along an arc of allowed labels, which exists by
\textup{(B4)} of Theorem~\ref{thm:br-barrier}; by the prohibition the meetings which remain
are singular, of fold type, and they are removed by a shift of the future torus. This
contradicts Theorem~\ref{thm:tt-rigidity}.

\subsection{The setting and the theorem}\label{ss:fp-setting}
Throughout the section a fold of a route, a tuned energy $E\in\cI$ and a fold passage
\textup{(}Definition~\ref{def:fx-passage}\textup{)} are fixed, and the notation of
Section~\ref{sec:fold-section} is used. From Theorem~\ref{thm:ft-ring} we use the central
chart\/ $\Phi_{\mathrm c}$ and only the following properties of it:
\begin{enumerate}[label=\textup{(\roman*)},leftmargin=*]
\item by Theorem~\ref{thm:ft-ring}\,(2), $\Phi_{\mathrm c}$ is a chart of the ring in the
sense of Section~\ref{ss:fx-charts}, with the coordinates $(\theta,r)$;
\item the edges of the fold ring are graphs of continuous functions $e_-<e_+$ of period one
in the central chart, so that $\Phi_{\mathrm c}(\Int\fA_{\mathrm f})=\{(\theta,r):e_-(\theta)<
r<e_+(\theta)\}$ \textup{(}Theorem~\ref{thm:ft-ring}\,(2), (4)\textup{)};
\item the circles of the ends \textup{(}Section~\ref{ss:fx-ends}\textup{)} are graphs of
functions of class $C^1$ in the central chart \textup{(}Theorem~\ref{thm:ft-ring}\,(4)\textup{)}.
\end{enumerate}
The twist of the step in the central chart, which is essential in
Section~\ref{sec:barrier}, is not used in this section.
We identify $\Int\fA_{\mathrm f}$ with $\Phi_{\mathrm c}(\Int\fA_{\mathrm f})$ and, as in
Section~\ref{ss:fx-suspension}, write $f$ for $f_{\Phi_{\mathrm c}}$, $\pi_\pm$ for
$\Phi_{\mathrm c}\circ\pi_\pm$ and $\mathsf b_\pm$ for $\mathsf b_\pm^{\Phi_{\mathrm c}}$; then
$\omega=dr\wedge d\theta$, and by Lemma~\ref{lem:fx-chart}
\begin{equation}\label{eq:fp-box}
 \mathsf b_\pm^*\,d\Lambda_0=dr\wedge d\theta+de\wedge ds,\qquad
 \mathsf b_\pm(s+d,x,e)=T_d\,\mathsf b_\pm\bigl(s,f(x),e\bigr).
\end{equation}
We denote by $\tilde f$ the lift of $f$ to the plane for which the lifted labels satisfy
$\tilde\pi_\pm\circ T_d=\tilde f^{-1}\circ\tilde\pi_\pm$ \textup{(}after
\eqref{eq:fx-area}\textup{)}; it commutes with the translation by $(1,0)$. By the last
paragraph before Lemma~\ref{lem:fx-two}, $(\tilde\fM^\circ,\pi_-,\pi_+)$ is a meeting
surface over the ring $\Int\fA_{\mathrm f}$ for the map $f$, and the exclusions do not
depend on the chart.

\emph{The meeting surface as a surface of class $C^3$.} Assume \ref{M1}. We use the
coordinates $(s,Y,j,p_s)$ of the reduced section\/ $\hat{\mathcal S}_*$. By the proof of
Lemma~\ref{lem:fx-surface}\,(b), the set $\tilde\fM^\circ$ is an open subset of the set
\[
 \bigl\{p_s=e^*_-(s,Y,j),\quad e^*_-(s,Y,j)=e^*_+(s,Y,j)\bigr\},
\]
on which $d(e^*_--e^*_+)\ne0$. So it is a surface of class $C^3$, and it is orientable,
since it projects diffeomorphically onto an open subset of a regular level set of the
function $e^*_--e^*_+$ of the variables $(s,Y,j)$. We regard
$\tilde\fM^\circ$ as a $C^3$ surface in this way, and we let $\nu$ be a nowhere vanishing
$2$-form of class $C^2$ on it. By Lemma~\ref{lem:fx-surface}\,(b) the maps $\pi_\pm$ are
of class $C^3$ on $\tilde\fM^\circ$; hence
\[
 \pi_+^*\omega=\pi_-^*\omega=\mathsf j\,\nu
\]
with a function $\mathsf j$ of class $C^2$; the first equality is
Lemma~\ref{lem:fx-surface}\,(b). The singular set is $\Sigma=\{\mathsf j=0\}$, and it is
the singular set of each of the two projections: $d\pi_\pm(w)$ is invertible if and only
if\/ $(\pi_\pm^*\omega)_w\ne0$ \textup{(}Section~\ref{ss:wd-meetings}\textup{)}. The new
exclusion is:
\begin{enumerate}[label=\textup{(M5)},leftmargin=*]
\item\label{M5} there is a closed discrete set $\Sigma_0\subset\Sigma$ such that the
restrictions of $\pi_-$ and $\pi_+$ to $\Sigma\setminus\Sigma_0$ are immersions and
$d\mathsf j\ne0$ at every point of\/ $\Sigma\setminus\Sigma_0$.
\end{enumerate}
Thus \ref{M3} holds with the set $\Sigma_0$ of \ref{M5}; in the rest of the section
$\Sigma_0$ denotes a fixed set with the properties of \ref{M5}. The condition $d\mathsf j\ne0$
at a point of $\Sigma$ does not depend on the choice of $\nu$, because another choice
multiplies $\mathsf j$ by a nowhere vanishing $C^1$ function; it does not depend on the
chart of the ring and on the moments of reading of the labels, since $f^k$ and the changes
of charts preserve $\omega$. Like \ref{M2}, \ref{M3} it is a condition on the level. It
says that outside $\Sigma_0$ both projections have simple folds along $\Sigma$; what is
used is proved in Lemma~\ref{lem:fp-fold}. Of the smoothness of the maps $\pi_\pm$ only the
class $C^2$ is used, and only there.

\begin{remark}\label{rem:fp-sigma}
The two projections have the same singular set because $\pi_+^*\omega=\pi_-^*\omega$, which
is the restriction to the meeting surface of the identity \eqref{eq:fx-area} for the two
sides. Neither this equality nor \ref{M5} involves the barrier.
\end{remark}

\begin{theorem}[transfer through a fold]\label{thm:fp-transfer}
Let $E\in\cI$ be a tuned energy, let\/ $\Reg$ satisfy \ref{Pe1}--\ref{Pe3}, and let the fold
passage satisfy the exclusions \ref{M1}--\ref{M4}, \ref{K1}, \ref{K2} of
Section~\ref{ss:fx-meet} and \ref{M5}. Let entrance data
$(S_{\mathrm i},C_{\mathrm i},\gamma_P,\beta_P)$ be given at one end of the fold and exit
data $(S_{\mathrm o},C_{\mathrm o},\delta_{\mathrm o},\gamma_Q,\beta_Q)$ at the other end
\textup{(}Definition~\ref{def:fx-ends}\textup{)}. Then $(\gamma_P,\gamma_Q)$ is a transfer
pair in\/ $\Reg$.
\end{theorem}

\emph{What is used from Theorem~\ref{thm:br-barrier}.} In the setting of the theorem
suppose that $(\gamma_P,\gamma_Q)$ is not a transfer pair. Then the hypotheses
\ref{br-H1}--\ref{br-H3} of Section~\ref{ss:br-setting} hold, and Theorem~\ref{thm:br-barrier}
gives a closed set $K\subset\fA_{\mathrm f}$ and an essential invariant circle\/ $\Gamma$.
We use only the following of their properties: $f(K)=K$, $C_{\mathrm i}\cap K=\varnothing$, and for every small regular chart
with the branch $S$ and every point $y$ of its domain, $S(y)\in K$ implies $y\in K$
\textup{(B1)}; $\Gamma\subset K$, $\Gamma\cap C_{\mathrm i}=\varnothing$, and\/ $\Gamma$ is
the graph $\{r=\psi(\theta)\}$ of a Lipschitz function $\psi$ in the central chart
\textup{(B2)}; the rotation number of $f$ on\/ $\Gamma$ is irrational \textup{(B3)}; and, if\/
$\mathfrak V$ is the component of the complement of $K$ in the open annulus between
$C_{\mathrm i}$ and\/ $\Gamma$ whose closure contains $C_{\mathrm i}$ \textup{(}the allowed
region\textup{)}, then\/ $\mathfrak V$ contains a collar of $C_{\mathrm i}$, namely the
points of this annulus at a small vertical distance from $C_{\mathrm i}$, $\Gamma$ lies in
the closure of\/ $\mathfrak V$, and for every $\epsilon>0$ and every finite set\/ $\mathsf E$
there is a simple closed curve in\/ $\mathfrak V$, not contractible in\/ $\T\times\R$, which
lies in the set\/ $\{|r-\psi(\theta)|<\epsilon\}$ and avoids\/ $\mathsf E$ \textup{(B4)}.

\emph{The two sides of the barrier.} By property \textup{(ii)} of the central chart the
complement of\/ $\Gamma$ in $\Int\fA_{\mathrm f}$ consists of the two connected regions
$\{e_-<r<\psi\}$ and $\{\psi<r<e_+\}$. The circle $C_{\mathrm i}$ is a graph by property
\textup{(iii)} and does not meet\/ $\Gamma$, so it lies in one of them.
Let $\sigma_\Gamma\in\{1,-1\}$ be such that it lies in
\[
 \mathfrak U_+=\bigl\{(\theta,r)\in\Int\fA_{\mathrm f}:\ \sigma_\Gamma\,(r-\psi(\theta))>0
 \bigr\},\qquad\text{and put}\qquad
 \mathfrak U_-=\bigl\{\sigma_\Gamma\,(r-\psi(\theta))<0\bigr\} .
\]
The region $\mathfrak U_+$ is the side of the entrance, which we call \emph{above}\/
$\Gamma$. Since $f$ maps $\Int\fA_{\mathrm f}$ and\/ $\Gamma$ onto themselves, it permutes
$\mathfrak U_\pm$, and $f(C_{\mathrm i})=C_{\mathrm i}$ gives $f(\mathfrak U_\pm)=
\mathfrak U_\pm$. The open annulus between $C_{\mathrm i}$ and\/ $\Gamma$ is the intersection
of\/ $\mathfrak U_+$ with the component of $\Int\fA_{\mathrm f}\setminus C_{\mathrm i}$ which
contains\/ $\Gamma$; it is invariant, and since $f(K)=K$ the map $f$ permutes the components
of its intersection with the complement of $K$. The closure of the component
$f(\mathfrak V)$ contains $f(C_{\mathrm i})=C_{\mathrm i}$, and\/ $\mathfrak V$ is the only
component with this property, because it contains a collar of $C_{\mathrm i}$ and every
such component contains points of the annulus close to $C_{\mathrm i}$, which lie in the
collar; so $f(\mathfrak V)=\mathfrak V$. Thus
\begin{equation}\label{eq:fp-invariant}
 f(\Gamma)=\Gamma,\qquad f(\mathfrak U_\pm)=\mathfrak U_\pm,\qquad
 f(\mathfrak V)=\mathfrak V,\qquad \mathfrak V\subset\mathfrak U_+,\qquad
 \mathfrak V\cap K=\varnothing .
\end{equation}
In particular whether a label lies on\/ $\Gamma$, in $\mathfrak U_\pm$ or in\/ $\mathfrak V$
does not depend on the index at which it is read.

The \emph{one-sided prohibition} is Corollary~\ref{cor:br-prohibition}: if
$w\in\tilde\fM^\circ\setminus\Sigma$ and $\pi_+(w)\in\Gamma$, then $\pi_-(w)\in K$, in
particular $\pi_-(w)\notin\mathfrak V$.

\subsection{Boxes}\label{ss:fp-boxes}
In this subsection\/ $\Gamma=\{r=\psi(\theta)\}$ is an essential invariant circle which is a
Lipschitz graph in the central chart. We use the finite coverings $\mathsf c_\mu:
T^*\T^2_{d,\mu}\to T^*\T^2_d$ of Section~\ref{ss:fx-covering}, and we write
$X_\mu=T^*\T^2_{d,\mu}$, with the coordinates $(Y,s,\mathcal J,\mathcal E)$, the Liouville
form $\lambda=\mathsf c_\mu^*\Lambda_0=\mathcal J\,dY+\mathcal E\,ds$, $\omega_X=d\lambda$
and the flat metric. Thus $X_\mu$ is the space $X$ of Section~\ref{ss:tt-setting} for the
lattice $\mu\Z\times\mu d\Z$ of the variables $q=(Y,s)$. Let $\mathsf p_\mu:\R^4\to X_\mu$ be
the projection of the universal covering, and for $(k,l)\in\Z^2$ let $t_{k,l}$ be the
translation of\/ $\R^4$ by $(k,ld,0,0)$. The translation $\tau_\Gamma$ of
Proposition~\ref{prop:fx-suspension}\,(d) acts on $X_\mu$ and on\/ $\R^4$ by the same formula.

\emph{Lifted box maps.} Let $\tilde{\mathcal A}=\{(\theta,r)\in\R^2:e_-(\theta)<r<e_+(\theta)\}$
be the lift of\/ $\Int\fA_{\mathrm f}$. For $(s,x,e)\in\R\times\tilde{\mathcal A}\times
(-e_0,e_0)$ let $\tilde{\mathsf b}_\pm(s,x,e)\in\R^4$ be the image under the lift of\/
$\Theta$ of the point of the section with the lifted coordinate $Y\in\R$ which has the time
$s$, the lifted label $x$ on the side $\pm$ \textup{(}after \eqref{eq:fx-area}\textup{)}
and the relative height $e$. By Lemma~\ref{lem:fx-box}, Proposition~\ref{prop:fx-embedding}
and \eqref{eq:fp-box}, $\tilde{\mathsf b}_\pm$ is a $C^1$ diffeomorphism onto an open subset
of\/ $\R^4$, injective on its whole domain, with $\tilde{\mathsf b}_\pm^*\omega_X=dr\wedge
d\theta+de\wedge ds$ \textup{(}we use the same letter for the form on $\R^4$\textup{)}, and
\begin{equation}\label{eq:fp-lift}
 \tilde{\mathsf b}_\pm(s,x+(1,0),e)=t_{1,0}\,\tilde{\mathsf b}_\pm(s,x,e),\qquad
 \tilde{\mathsf b}_\pm(s+d,x,e)=t_{0,1}\,\tilde{\mathsf b}_\pm\bigl(s,\tilde f(x),e\bigr).
\end{equation}
Fix $\rho_0\in(0,e_0)$ such that $\psi-e_->2\rho_0$ and $e_+-\psi>2\rho_0$.

\begin{definition}[boxes]\label{def:fp-box}
For $s_1<s_2$, $\theta_1<\theta_2$ and $0<\rho\le\rho_0$ the \emph{box}
$\mathfrak B=\mathfrak B(s_1,s_2;\theta_1,\theta_2;\rho)$ is the set of the
$(s,\theta,r,e)\in\R^4$ with $s_1<s<s_2$, $\theta_1<\theta<\theta_2$,
$|r-\psi(\theta)|<\rho$, $|e|<\rho$; its \emph{working part} is
$\mathfrak B^{\mathrm w}=\mathfrak B(s_1+2d,s_2-2d;\theta_1+2,\theta_2-2;\rho/2)$. For an
integer $\mu\ge1$, a sign $\pm$ and $(k,l)\in\Z^2$ the \emph{box map} is
\[
 \beta=\tau_\Gamma\circ\mathsf p_\mu\circ t_{k,l}\circ\tilde{\mathsf b}_\pm
 \quad\text{on the closure }\overline{\mathfrak B}.
\]
The box is \emph{embedded} if\/ $s_2-s_1<\mu d$ and $\theta_2-\theta_1<\mu$. We put
\[
 A_\pm=\tau_\Gamma\bigl(\mathsf c_\mu^{-1}(A_\pm(\Gamma))\bigr),\qquad
 N^\mu_\pm=\tau_\Gamma\bigl(\mathsf c_\mu^{-1}(\Theta(N_\pm))\bigr)\subset X_\mu .
\]
\end{definition}

Boxes and their sections are shown in Figure~\ref{fig:boxes}; its part~(c) concerns
Proposition~\ref{prop:fp-cover}.

\input{figures/fig-boxes}

\begin{lemma}[boxes]\label{lem:fp-box}
Let $\beta$ be the box map of an embedded box\/ $\mathfrak B$ of the side $\pm$, with the
indices $\mu$, $(k,l)$. Then $\beta$ is injective on\/ $\overline{\mathfrak B}$ and is a
$C^1$ diffeomorphism of\/ $\mathfrak B$ onto an open subset of $X_\mu$, and:
\begin{enumerate}[label=\textup{(\alph*)},leftmargin=*]
\item $\beta^*\omega_X=dr\wedge d\theta+de\wedge ds$;
\item $\beta(s,\theta,r,e)\in N^\mu_\pm$ if and only if $e=0$, and $\beta(s,\theta,r,e)\in
A_\pm$ if and only if $e=0$ and $r=\psi(\theta)$;
\item the map $\ell_\beta:\beta(\overline{\mathfrak B})\to\hat{\mathcal S}_*$,
$\beta(s,x,e)\mapsto\mathsf b_\pm(s+ld,f^{-l}(x),e)$ \textup{(}$x$ taken modulo $(1,0)$\textup{)},
is continuous, and its image is compact; two points of\/ $\beta(\overline{\mathfrak B})$
have the same image if and only if their box coordinates differ by an integer translation
of the angle, so $\ell_\beta$ is not injective in general; every point of\/
$\beta(\mathfrak B)$ has an open neighbourhood $O\subset\beta(\mathfrak B)$ which
$\ell_\beta$ maps homeomorphically onto an open subset of\/ $\hat{\mathcal S}_*$, with
$\ell_\beta(O\cap N^\mu_\pm)=\ell_\beta(O)\cap\hat N_\pm$ for both signs; the point
$\ell_\beta(m)$ is a lift in time of the point of\/ $\mathcal S_*$ which corresponds to $m$,
and for $m=\beta(s,x,0)$ its label read at the index $l$ is $x$ modulo $(1,0)$;
\item let $\beta^-$, $\beta^+$ be box maps of embedded boxes $\mathfrak B^-$, $\mathfrak B^+$
of the two sides, with the same $\mu$, and let
$m=\beta^-(s_-,x_-,0)=\beta^+(s_+,x_+,0)$ for points $(s_\pm,x_\pm,0)$ of the closed boxes.
Then $\hat w=\ell_{\beta^-}(m)$ belongs to\/
$\tilde\fM^\circ$, and there are integers $j_-,j_+$ with $\pi_-(\hat w)=f^{j_-}(x_-)$,
$\pi_+(\hat w)=f^{j_+}(x_+)$.
\end{enumerate}
\end{lemma}

\begin{proof}
Two points of\/ $\R^4$ have the same image in $X_\mu$ if and only if they differ by
$(k'\mu,l'\mu d,0,0)$ with $(k',l')\in\Z^2$. By \eqref{eq:fp-lift},
$t_{k'\mu,l'\mu}\tilde{\mathsf b}_\pm(s,x,e)=\tilde{\mathsf b}_\pm(s+l'\mu d,
\tilde f^{-l'\mu}(x)+(k'\mu,0),e)$, so by the injectivity of\/ $\tilde{\mathsf b}_\pm$ two
points $(s,x,e)$, $(s',x',e')$ of the domain have the same image under $\mathsf p_\mu\circ
t_{k,l}\circ\tilde{\mathsf b}_\pm$ if and only if $e'=e$, $s'=s+l'\mu d$ and
$x'=\tilde f^{-l'\mu}(x)+(k'\mu,0)$ for some $(k',l')$. In\/ $\overline{\mathfrak B}$ this
forces $l'=0$, since the extent of the times is less than $\mu d$, and then $k'=0$, since
the extent of the angles is less than $\mu$. The translations, the covering and
$\tau_\Gamma$ preserve $\omega_X$, so $\beta$ is a local $C^1$ diffeomorphism with (a); being
injective, it is a diffeomorphism onto an open set.

(b) The side $N_\pm$ is the graph $\{p_s=e^*_\pm\}$ over the variables $(s,Y,j)$, so the
point $\mathsf b_\pm(s,x,e)$ lies on it if and only if $e=0$; this is not changed by the
covering, by $t_{k,l}$ and by $\tau_\Gamma$, which is applied to both $N^\mu_\pm$ and the
box. The set $A_\pm$ is the image of\/ $\tilde{\mathsf b}_\pm(\R\times\tilde\Gamma\times\{0\})$,
where $\tilde\Gamma$ is the lift of\/ $\Gamma$. By the description of the identifications,
$\beta(s,x,e)\in A_\pm$ if and only if $e=0$ and $\tilde f^{-l'\mu}(x)+(k'\mu,0)\in\tilde
\Gamma$ for some $(k',l')$, that is, $x\in\tilde\Gamma$, since $\tilde\Gamma$ is invariant
under $\tilde f$ and under the translation by $(1,0)$.

(c) By \eqref{eq:fp-lift}, $t_{k,l}\tilde{\mathsf b}_\pm(s,x,e)=\tilde{\mathsf b}_\pm(s+ld,
\tilde f^{-l}(x)+(k,0),e)$, whose projection to the time-lifted section is
$\mathsf b_\pm(s+ld,f^{-l}(x),e)$. So $\ell_\beta$ is well defined, since $\beta$ is injective
on\/ $\overline{\mathfrak B}$; it is the composition of the inverse of\/ $\beta$, which is a
homeomorphism of the compact set $\beta(\overline{\mathfrak B})$ onto\/ $\overline{\mathfrak
B}$, with a continuous map, so it is continuous and its image is compact. Since $\mathsf
b_\pm$ and $f^{-l}$ are injective, $\ell_\beta(\beta(s,x,e))=\ell_\beta(\beta(s',x',e'))$
if and only if $s'=s$, $e'=e$ and $x'-x\in\Z\times\{0\}$; if the angular extent of the box
is at least one, there are such pairs of distinct points. By the formula above,
$\ell_\beta(m')$ is obtained from $m'$ by $\tau_\Gamma^{-1}$, by the covering $\mathsf c_\mu$,
by the inverse of\/ $\Theta$ and by the lift in time with the time $s'+ld$, where $s'$ is the
box time of $m'$, which depends continuously on $m'$. Let $m\in\beta(\mathfrak B)$ and let
$O\subset\beta(\mathfrak B)$ be an open neighbourhood of $m$ on which $\mathsf c_\mu\circ
\tau_\Gamma^{-1}$ is injective and the box time differs from that of $m$ by less than
$\frac12d$. Each of the four maps is a homeomorphism of an open set onto an open set, so
$\ell_\beta$ maps $O$ homeomorphically onto an open subset of\/ $\hat{\mathcal S}_*$. By the
definition of $N^\mu_\pm$ the first three maps carry $O\cap N^\mu_\pm$ onto the intersection
of the image of $O$ with $N_\pm$, and $\hat N_\pm$ is the lift of $N_\pm$ in the time; so
$\ell_\beta(O\cap N^\mu_\pm)=\ell_\beta(O)\cap\hat N_\pm$. The label of\/
$\mathsf b_\pm(s+ld,f^{-l}(x),0)$ read at the index $0$ is $f^{-l}(x)$, and read at the
index $l$ it is $x$ modulo $(1,0)$.

(d) By (b) the point $m$ lies on $N^\mu_-$ and on $N^\mu_+$; so the corresponding point of\/
$\mathcal S_*$ lies on $N_-\cap N_+$, and so does its lift $\hat w=\ell_{\beta^-}(m)$, since
$\hat N_\pm$ are invariant under $T_d$. The point $\ell_{\beta^+}(m)$ is another lift in time,
$\ell_{\beta^+}(m)=T_d^{\,i}\,\hat w$ for some $i\in\Z$. By (c) and \eqref{eq:fx-shift},
$\pi_-(\hat w)=f^{-l_-}(x_-)$ and $\pi_+(\hat w)=f^{\,i}(\pi_+(\ell_{\beta^+}(m)))
=f^{\,i-l_+}(x_+)$, where $l_\pm$ are the indices of the two box maps. Both labels lie in
$\Int\fA_{\mathrm f}$, so $\hat w\in\tilde\fM^\circ$.
\end{proof}

\subsection{The finite covering}\label{ss:fp-cover}
Let\/ $\Gamma=\{r=\psi(\theta)\}$ be an essential invariant circle which is a Lipschitz graph
in the central chart and on which $f$ has an irrational rotation number. Let
\[
 Z=A_-(\Gamma)\cap A_+(\Gamma)\subset T^*\T^2_d ,
\]
a compact set, and let $\hat Z\subset\hat{\mathcal S}_*$ be the set of the lifts in time of
its points. A point of $Z$ lies on both sides and has both labels on\/ $\Gamma$; so
$\hat Z$ is the set of the points $w\in\tilde\fM^\circ$ with $\pi_-(w)\in\Gamma$ and
$\pi_+(w)\in\Gamma$, and it is closed in $\hat{\mathcal S}_*$ and invariant under $T_d$. The
homeomorphism induced by $f$ on\/ $\Gamma$ preserves the orientation \textup{(}proof of
Proposition~\ref{prop:fx-suspension}\,(a)\textup{)}, so the setting of
Section~\ref{ss:wd-graph} holds for $f$ on $\mathcal D_f=\Int\fA_{\mathrm f}$; let $\cM$ be
the minimal set of $f|_\Gamma$. We measure the lengths of arcs of\/ $\Gamma$ by the angle
$\theta$, so that disjoint arcs have total length at most one.

\begin{proposition}[finite covering]\label{prop:fp-cover}
Let the fold passage satisfy the exclusions \ref{M1}--\ref{M4}, \ref{K1}, \ref{K2}.
\begin{enumerate}[label=\textup{(\roman*)},leftmargin=*]
\item If $C\subset\hat Z$ is compact and connected and has more than one point, then each
of the sets $\pi_-(C)$, $\pi_+(C)$ has more than one point and is contained in the closure
of one gap of\/ $\cM$.
\item There is an integer $N_*\ge1$ such that for every $k\in\Z$ no connected subset of\/
$\hat Z$ meets both $\{s=kd\}$ and $\{s=(k+N_*)d\}$. There is a compact set $Z_*\subset
\hat Z$, open and closed in $\hat Z$, which meets every orbit of $T_d$ in $\hat Z$ in exactly
one point; the projection $Z_*\to Z$ is a homeomorphism.
\item Suppose $Z\ne\varnothing$. There are an integer $\mu\ge1$, a finite set\/ $\mathsf N$
and, for $\nu\in\mathsf N$, a nonempty compact set $Z_\nu\subset X_\mu$, embedded boxes\/
$\mathfrak B^-_\nu$, $\mathfrak B^+_\nu$ of the past and of the future side with box maps
$\beta^-_\nu$, $\beta^+_\nu$, and open sets $V_\nu$, $U_\nu$, $O_\nu$ of $X_\mu$, such that
\[
 A_-\cap A_+=\bigsqcup_{\nu\in\mathsf N}Z_\nu,\qquad
 Z_\nu\subset V_\nu,\quad \overline V_\nu\subset U_\nu,\quad\overline U_\nu\subset O_\nu,
 \qquad \overline O_\nu\subset\beta^-_\nu(\mathfrak B^{-,\mathrm w}_\nu)\cap
 \beta^+_\nu(\mathfrak B^{+,\mathrm w}_\nu),
\]
the closures $\overline O_\nu$ are compact and pairwise disjoint, and the labels of the
points of\/ $\overline O_\nu$ in the two boxes lie in the compact set
$\{|r-\psi(\theta)|\le\rho_0/2\}\subset\Int\fA_{\mathrm f}$.
\item For $\nu\in\mathsf N$ let\/ $\mathfrak M_\nu$ be the set of the points
$m\in\beta^-_\nu(\overline{\mathfrak B^-_\nu})\cap\beta^+_\nu(\overline{\mathfrak B^+_\nu})$
which lie on $N^\mu_-\cap N^\mu_+$. Then\/ $\mathfrak M_\nu$ is compact,
$\ell_{\beta^-_\nu}(\mathfrak M_\nu)$ is a compact subset of\/ $\tilde\fM^\circ$, and the set
$\mathsf E_\nu\subset\Int\fA_{\mathrm f}$ of the past box coordinates $x$ \textup{(}modulo
$(1,0)$\textup{)} of the points $m=\beta^-_\nu(s,x,0)\in\mathfrak M_\nu$ with
$\ell_{\beta^-_\nu}(m)\in\Sigma_0$ is finite.
\end{enumerate}
\end{proposition}

The pieces of\/ \textup{(iii)} are shown in Figure~\ref{fig:boxes}\,(c).

\begin{proof}
(i) This is Theorem~\ref{thm:wd-compact} for the meeting surface\/ $(\tilde\fM^\circ,\pi_-,
\pi_+)$ over the ring $\Int\fA_{\mathrm f}$, which satisfies \ref{M2}, \ref{M3} and, locally
with respect to the cover by the sets\/ $\tilde\fM^\circ\cap\{s_1<s<s_1+d\}$, the hypotheses
\ref{M4}, \ref{K1}, \ref{K2} \textup{(}Lemma~\ref{lem:fx-surface}\,(b) and the paragraph
after it\textup{)}; the set $C$ is a compact connected subset of\/ $\tilde\fM^\circ$ with
more than one point and with both labels on\/ $\Gamma$.

(ii) Let $\pi=\pi_-:\hat Z\to\Gamma$; it is continuous, and $\pi\circ T_d=f^{-1}\circ\pi$ by
\eqref{eq:fx-shift}. For $k\in\Z$ the set $\hat Z_k=\hat Z\cap\{kd\le s\le(k+1)d\}$ is
compact, because the projection of\/ $\hat{\mathcal S}_*\cap\{kd\le s\le(k+1)d\}$ to
$\mathcal S_*$ is continuous and proper and $Z$ is compact. Steps~2--4 of the proof of
Proposition~\ref{prop:ps-gap} use only these facts, Lemma~\ref{lem:wd-minimal}\,(e),
Lemma~\ref{lem:ps-cut} and the conclusion of Step~1 of that proof, which here is (i).
Step~2 gives a number $b_0>0$ \textup{(}or the absence of crossings\textup{)} and an
integer $N=N_*$; Step~3 shows that no connected subset of\/ $\hat Z$ meets both $\{s=0\}$
and $\{s=N_*d\}$, and by the invariance under $T_d$ the same holds for $\{s=kd\}$ and
$\{s=(k+N_*)d\}$; Step~4 gives an open and closed set $V_0\subset\hat Z$ with $T_dV_0
\supset V_0$ such that $Z_*=T_dV_0\setminus V_0$ is compact, open and closed in $\hat Z$,
contained in $\{0<s<(N_*+1)d\}$, the sets $T_d^kZ_*$, $k\in\Z$, are pairwise disjoint and
cover $\hat Z$, and $Z_*\to Z$ is a homeomorphism.

(iii) \emph{A partition.} Let $C$ be a component of $Z_*$. By (i), $\pi_-(C)$ is a point or
lies in the closure of a gap, which is a closed arc of length less than one
\textup{(}Lemma~\ref{lem:wd-minimal}\,(d)\textup{)}; so there is an open arc $I_C\subset\Gamma$
of length less than one with $\pi_-(C)\subset I_C$. By Lemma~\ref{lem:wd-qc}, $C$ is the
intersection of the open and closed subsets of $Z_*$ which contain it; their complements
cover the compact set $Z_*\setminus\pi_-^{-1}(I_C)$, so finitely many of them do, and there
is an open and closed set $Q_C$ with $C\subset Q_C\subset\pi_-^{-1}(I_C)$. Finitely many of
the sets $Q_C$ cover $Z_*$; removing from each of them the preceding ones and discarding the
empty sets we obtain a partition $Z_*=P_1\sqcup\dots\sqcup P_n$, $n\ge1$, into nonempty open
and closed sets such that each $\pi_-(P_i)$ lies in an open arc of\/ $\Gamma$ of length less
than one; $Z_*$ is not empty because $Z$ is not.

\emph{Lifts.} On such an arc the angle has a continuous real lift. So there is a continuous
function $\tilde\theta_-$ on $P_i$ such that $\tilde x_-(w)=(\tilde\theta_-(w),
\psi(\tilde\theta_-(w)))\in\tilde\Gamma$ lies over $\pi_-(w)$. Let $s(w)$ be the time of $w$
and $\tilde w=\tilde{\mathsf b}_-(s(w),\tilde x_-(w),0)$; then $w\mapsto\tilde w$ is a
continuous lift of $P_i$ into\/ $\R^4$, and its image $\tilde P_i$ is compact. Since $\tilde w$
lies on the lift of $N_+$ and its future label lies on\/ $\Gamma$, there is a unique
$\tilde x_+(w)\in\tilde\Gamma$ with $\tilde w=\tilde{\mathsf b}_+(s(w),\tilde x_+(w),0)$,
and it depends continuously on $w$. Let $[s^i_1,s^i_2]$ be the range of $s$ on $P_i$ and
$[\theta^{i,\pm}_1,\theta^{i,\pm}_2]$ the ranges of the angles of\/ $\tilde x_\pm$, and put
\[
 \mathfrak B^\pm_i=\mathfrak B\bigl(s^i_1-3d,\ s^i_2+3d;\ \theta^{i,\pm}_1-3,\
 \theta^{i,\pm}_2+3;\ \rho_0\bigr).
\]
Then $\tilde P_i\subset\tilde{\mathsf b}_\pm(\mathfrak B^{\pm,\mathrm w}_i\cap\{r=\psi(\theta),
e=0\})$. Choose an integer $\mu$ greater than $(s^i_2-s^i_1)/d+6$ and than
$\theta^{i,\pm}_2-\theta^{i,\pm}_1+6$ for all $i$ and both signs; all the boxes
$\mathfrak B^\pm_i$ are embedded.

\emph{The pieces.} Let $\tilde Z$ be the preimage of $Z$ in\/ $\R^4$. Every point of\/ $\tilde Z$
is of the form $t_{k,l}(\tilde w)$ with $\tilde w\in\tilde P_i$ for exactly one triple
$(i,k,l)$: its projection to $T^*\T^2_d$, a point of $Z$, has exactly one lift in time $w$
in $Z_*$, which lies in exactly one $P_i$, and the preimages of this point of $Z$ in\/
$\R^4$ are the points $t_{k,l}(\tilde w)$, which are distinct for distinct $(k,l)$.
Let\/ $\mathsf N$ be the set of the triples
$\nu=(i,k,l)$ with $1\le i\le n$ and $0\le k,l<\mu$, and put
\[
 Z_\nu=\tau_\Gamma\bigl(\mathsf p_\mu(t_{k,l}(\tilde P_i))\bigr),\qquad
 \mathfrak B^\pm_\nu=\mathfrak B^\pm_i,\qquad
 \beta^\pm_\nu=\tau_\Gamma\circ\mathsf p_\mu\circ t_{k,l}\circ\tilde{\mathsf b}_\pm .
\]
Since $\mathsf c_\mu^{-1}(Z)=\mathsf p_\mu(\tilde Z)$ and two points of\/ $\tilde Z$ have the
same image in $X_\mu$ if and only if they differ by an element of $\mu\Z\times\mu d\Z$, the
sets $Z_\nu$ are pairwise disjoint and their union is $A_-\cap A_+$. Each $Z_\nu$ is compact
and contained in the open set $\beta^-_\nu(\mathfrak B^{-,\mathrm w}_\nu)\cap\beta^+_\nu
(\mathfrak B^{+,\mathrm w}_\nu)$. Let $\delta_O>0$ be less than one half of the smallest
distance between two of the sets $Z_\nu$ and so small that the closed
$\delta_O$-neighbourhood of every $Z_\nu$ is compact and contained in this open set, and
let $O_\nu$, $U_\nu$, $V_\nu$ be the open $\delta_O$-, $\frac12\delta_O$- and
$\frac14\delta_O$-neighbourhoods of $Z_\nu$. The last assertion holds because the labels of
the points of $\beta^\pm_\nu(\mathfrak B^{\pm,\mathrm w}_\nu)$ satisfy
$|r-\psi(\theta)|<\rho_0/2$.

(iv) The set\/ $\mathfrak M_\nu$ is closed in the compact set
$\beta^-_\nu(\overline{\mathfrak B^-_\nu})\cap\beta^+_\nu(\overline{\mathfrak B^+_\nu})$,
because by Lemma~\ref{lem:fp-box}\,(b) it is the set where the two relative heights, which
are continuous functions there, vanish. By Lemma~\ref{lem:fp-box}\,(c), (d), $\ell_{\beta^-_\nu}$
maps it continuously into\/ $\tilde\fM^\circ$, so its image is a compact subset of\/
$\tilde\fM^\circ$. The set $\Sigma_0$ is closed and discrete in\/ $\tilde\fM^\circ$, so it
has only finitely many points in this compact set. If\/ $\ell_{\beta^-_\nu}(m)=w$ for
$m=\beta^-_\nu(s,x,0)$, then by Lemma~\ref{lem:fp-box}\,(c) the point $x$ modulo $(1,0)$ is
the label of $w$ read at the index $l$ of the box map, that is $f^l(\pi_-(w))$; so all the
points $m$ with the same image $w$ have the same past box coordinate modulo $(1,0)$, and
$\mathsf E_\nu$ has at most as many points as\/ $\Sigma_0\cap\ell_{\beta^-_\nu}(\mathfrak
M_\nu)$.
\end{proof}

\subsection{Meetings of fold type}\label{ss:fp-fold}

\begin{lemma}[meetings of fold type]\label{lem:fp-fold}
Assume the hypotheses of Theorem~\textup{\ref{thm:fp-transfer}} and that $(\gamma_P,\gamma_Q)$
is not a transfer pair, and let\/ $\Gamma$, $\mathfrak V$, $\mathfrak U_\pm$ be as in
Section~\textup{\ref{ss:fp-setting}}. Let $w\in\Sigma\setminus\Sigma_0$ with
$\pi_+(w)\in\Gamma$ and $\pi_-(w)\in\mathfrak V$. Then there are a sign $\varepsilon(w)\in
\{+,-\}$ and an open neighbourhood $N_w$ of $w$ in\/ $\tilde\fM^\circ$ such that
$\pi_+(N_w)\subset\mathfrak U_{\varepsilon(w)}\cup\Gamma$, $\pi_+(z)\in\mathfrak
U_{\varepsilon(w)}$ for every $z\in N_w\setminus\Sigma$, and $N_w\setminus\Sigma$ is dense in
$N_w$.
\end{lemma}

The fold coordinates of the proof and the use of the lemma in
Proposition~\ref{prop:fp-moves} are shown in Figure~\ref{fig:fold-meetings}.

\input{figures/fig-fold-meetings}

\begin{proof}
\emph{Smoothness.} We use that $\tilde\fM^\circ$ is a surface of class $C^3$
\textup{(}Section~\ref{ss:fp-setting}\textup{)}, that $\pi_+$ is of class $C^2$
\textup{(}Lemma~\ref{lem:fx-surface}\,(b)\textup{)}, that
$d\mathsf j(w)\ne0$ and that $\pi_+|_{\Sigma\setminus\Sigma_0}$ is an immersion, by
\ref{M5}, and of $\pi_-$ only its continuity.
We work with lifts of $\pi_+$ to the plane near $w$.

\emph{Fold coordinates.} The rank of $d\pi_+(w)$ is one: it is not two since $w\in\Sigma$,
and not zero since $\pi_+|_\Sigma$ is an immersion at $w$. Choose linear coordinates
$(u_1,u_2)$ of the plane of $(\theta,r)$, centred at $\pi_+(w)$, such that the image of
$d\pi_+(w)$ is the axis $\{u_2=0\}$, and let $c_0\ne0$ be the constant with $\omega=c_0\,
du_2\wedge du_1$. The function $x=u_1\circ\pi_+$ is of class $C^2$ with $dx(w)\ne0$, and
$\ker dx(w)=\ker d\pi_+(w)$, because $du_2\circ d\pi_+(w)=0$. Complete $x$ by a $C^2$
function $y$ to coordinates $(x,y)$ of class $C^2$ centred at $w$; then
$u\circ\pi_+=(x,\phi(x,y))$ with $\phi=u_2\circ\pi_+$ of class $C^2$, and
$\phi(0)=\partial_x\phi(0)=\partial_y\phi(0)=0$. Now
$\pi_+^*\omega=c_0\,d\phi\wedge dx=c_0\,\partial_y\phi\,dy\wedge dx$, and $dy\wedge dx=
k\,\nu$ with a nowhere vanishing function $k$ of class $C^1$; so
$\mathsf j=c_0k\,\partial_y\phi$ near $w$, $\Sigma=\{\partial_y\phi=0\}$, and since
$\partial_y\phi(w)=0$ we get $d\mathsf j(w)=c_0k(w)\,d(\partial_y\phi)(w)$, which is not zero.
Hence $T_w\Sigma=\ker d(\partial_y\phi)(w)$. The differential of $\pi_+$ at $w$ in the
coordinates is $(dx,0)$, so the immersion property says that $\partial_y\notin T_w\Sigma$,
that is, $\partial_y^2\phi(w)\ne0$. Replacing $u_2$ by $-u_2$ if necessary we assume
$\partial_y^2\phi(w)>0$.

\emph{The two halves.} Choose $\delta>0$ such that $\partial_y^2\phi>0$ on the closed square
$\{|x|,|y|\le\delta\}$ in the chart, and then $\delta'\in(0,\delta]$ such that
$\partial_y\phi(x,-\delta)<0<\partial_y\phi(x,\delta)$ for\/ $|x|\le\delta'$. For each such
$x$ the function $y\mapsto\partial_y\phi(x,y)$ is strictly increasing on $[-\delta,\delta]$
and has exactly one zero $y=y_\Sigma(x)\in(-\delta,\delta)$; $y_\Sigma$ is continuous, and
$\Sigma\cap R=\{y=y_\Sigma(x)\}$, where $R=\{|x|<\delta',\ |y|<\delta\}$. The function
$\phi(x,\cdot)$ is strictly convex on $[-\delta,\delta]$ with its minimum at $y_\Sigma(x)$.
The sets $R_\pm=\{z\in R:\pm(y-y_\Sigma(x))>0\}$ are connected, as images of\/
$(-\delta',\delta')\times(0,1)$ under the continuous maps $(x,t)\mapsto(x,y_\Sigma(x)\pm
t(\delta\mp y_\Sigma(x)))$, and $R\setminus\Sigma=R_+\sqcup R_-$; in particular
$R\setminus\Sigma$ is dense in $R$. Let $c$ be a number with $\phi(0,y_\Sigma(0))<c<
\min(\phi(0,\delta),\phi(0,-\delta))$. By the intermediate value theorem there are
$y_+\in(y_\Sigma(0),\delta)$ and $y_-\in(-\delta,y_\Sigma(0))$ with $\phi(0,y_\pm)=c$;
thus the point with the coordinates $u=(0,c)$ belongs to $\pi_+(R_+)\cap\pi_+(R_-)$.

\emph{The prohibition.} Since $\pi_-$ is continuous and\/ $\mathfrak V$ is open, shrinking
$\delta$ and $\delta'$ we may assume $\pi_-(R)\subset\mathfrak V$. By
Corollary~\ref{cor:br-prohibition}, $\pi_+(z)\notin\Gamma$ for every $z\in R\setminus\Sigma$.
The sets $\pi_+(R_\pm)$ are connected subsets of\/ $\Int\fA_{\mathrm f}\setminus\Gamma=
\mathfrak U_+\sqcup\mathfrak U_-$, so each lies in one of\/ $\mathfrak U_\pm$, and since they
meet, in the same one, $\mathfrak U_{\varepsilon(w)}$. The set $\Sigma\cap R$ lies in the
closure of $R_+$, so $\pi_+(\Sigma\cap R)$ lies in the closure of\/ $\mathfrak
U_{\varepsilon(w)}$ in $\Int\fA_{\mathrm f}$, which is\/ $\mathfrak U_{\varepsilon(w)}\cup
\Gamma$. Put $N_w=R$.
\end{proof}

The sign $\varepsilon(w)$ is unique, since $N_w\setminus\Sigma\ne\varnothing$. Nothing is
claimed about the tangent of\/ $\Gamma$, which may not exist.

\subsection{A planar lemma}\label{ss:fp-planar}
In this subsection $(a,b)$ are the coordinates of\/ $\R^2$, the area form is $db\wedge da$,
and $D=\{|z|<1\}$ is the open unit disc. A \emph{$C^\infty$ Jordan curve} is the image of a
$C^\infty$ embedding of\/ $\T$ into\/ $\R^2$. A map defined on the closure $\bar G$ of an
open set $G$ is \emph{of class $C^\infty$ on $\bar G$} if all the partial derivatives of
its restriction to $G$ extend continuously to $\bar G$; by Seeley's extension theorem
\cite{Seeley64}, applied in local coordinates in which the boundary is a line, if $\partial
G$ is a $C^\infty$ curve such a map is the restriction of a $C^\infty$ map on a neighbourhood
of\/ $\bar G$. The external results used in this subsection are this theorem and those
which enter the proof of the following form of the smooth Schoenflies theorem.

\begin{lemma}[smooth Schoenflies theorem]\label{lem:fp-disc}
Let\/ $\mathcal J\subset\R^2$ be a $C^\infty$ Jordan curve and $\Omega$ the bounded component
of\/ $\R^2\setminus\mathcal J$. Then there is a homeomorphism $F$ of\/ $\bar D$ onto
$\bar\Omega$ which is of class $C^\infty$ on $\bar D$, whose inverse is of class $C^\infty$
on $\bar\Omega$, and with $\det DF\ne0$ on $\bar D$.
\end{lemma}

\begin{proof}
By the Jordan curve theorem \cite[Proposition~2B.1]{Hatcher02} the complement of\/
$\mathcal J$ has exactly two components, and exactly one of them, $\Omega$, is bounded. Every
point $p\in\mathcal J$ has a disc neighbourhood which $\mathcal J$ divides into two
half-discs, depending continuously on $p$; the component containing the half-disc on a
given side is locally constant along $\mathcal J$, hence constant; every component of the
complement has boundary points on $\mathcal J$, so it contains the half-discs of one side;
since there are two components, $\partial\Omega=\mathcal J$. The domain $\Omega$ is simply
connected, because its complement in the Riemann sphere is connected. Let $F$ be a
conformal map of $D$ onto $\Omega$, which exists by the Riemann mapping theorem. By
Carath\'eodory's theorem \cite[Chapter~2]{Pommerenke92} it extends to a homeomorphism of\/
$\bar D$ onto
$\bar\Omega$. The curve\/ $\mathcal J$ is of class $C^{n,\alpha}$ for every $n\ge1$ and
$0<\alpha<1$, in particular it is Dini-smooth, so by the theorems of Kellogg and Warschawski
\cite[Theorems~3.5 and~3.6]{Pommerenke92} every derivative $F^{(n)}$ has a continuous
extension to $\bar D$ \textup{(}Theorem~3.6\textup{)}, and $F'\ne0$ on $\bar D$
\textup{(}Theorem~3.5\textup{)}. The partial derivatives of\/ $\re F$, $\im F$
are linear combinations of the $F^{(n)}$, and $\det DF=|F'|^2$. The inverse map is
holomorphic in $\Omega$, and its derivatives are polynomials in the functions
$F^{(n)}\circ F^{-1}$ and $1/F'\circ F^{-1}$, which are continuous on $\bar\Omega$.
\end{proof}

\begin{lemma}[extension from a collar]\label{lem:fp-collar}
Let\/ $\mathcal J,\mathcal J'$ be $C^\infty$ Jordan curves, $\Omega,\Omega'$ the bounded
components of their complements, $\mathcal N$ an open neighbourhood of\/ $\mathcal J$ and
$\Phi_0:\mathcal N\to\R^2$ a $C^\infty$ embedding onto an open set with $\Phi_0(\mathcal J)=
\mathcal J'$ and $\Phi_0(\mathcal N\cap\Omega)\subset\Omega'$. Then there is a homeomorphism
$\Phi$ of\/ $\bar\Omega$ onto $\bar\Omega'$ which is a $C^\infty$ diffeomorphism of\/ $\Omega$
onto $\Omega'$ and coincides with $\Phi_0$ on a neighbourhood of\/ $\mathcal J$ in
$\bar\Omega$.
\end{lemma}

\begin{proof}
Let $F$, $F'$ be the maps of Lemma~\ref{lem:fp-disc} for\/ $\mathcal J$ and\/ $\mathcal J'$,
extended to $C^\infty$ maps near $\bar D$. The map $g=F'^{-1}\circ\Phi_0\circ F$ is defined
and of class $C^\infty$ on a neighbourhood of $S^1$ in $\bar D$, it is injective, maps $S^1$
onto $S^1$ and points of $D$ to points of $D$. If\/ $g|_{S^1}$ has degree $-1$ we replace
$F'$ by $F'\circ\kappa$, $\kappa(z)=\bar z$; so we may assume that the degree is one. We use
the coordinates $(\varphi,t)\in\R\times[0,t_0]$, $z=(1-t)e^{2\pi i\varphi}$, on a collar
on which $g$ is defined, and write $g(\varphi,t)=(P(\varphi,t),T(\varphi,t))$ with a lift
$P$ such that $P(\varphi+1,t)=P(\varphi,t)+1$. Then $T(\varphi,0)=0$, $T>0$ for $t>0$, and
the Jacobian of $g$ at $t=0$ is $\partial_\varphi P\,\partial_tT$; so $\partial_tT(\varphi,0)
>0$ and, since the degree is one, $\partial_\varphi P(\varphi,0)>0$. By Seeley's theorem we
extend $P-\varphi$ and $T$ to $C^\infty$ functions of period one in $\varphi$ for\/
$|t|<t_0$.

For $0\le\lambda\le1$ let $g_\lambda=(P_\lambda,T_\lambda)=(1-\lambda)(\varphi,t)+\lambda(P,T)$.
At $t=0$ we have $T_\lambda=0$, $\partial_\varphi P_\lambda=(1-\lambda)+\lambda\,
\partial_\varphi P>0$, and $Dg_\lambda$ is triangular with the positive diagonal entries
$\partial_\varphi P_\lambda$ and $(1-\lambda)+\lambda\,\partial_tT$. Hence the map
$G(\lambda,\varphi,t)=(\lambda,g_\lambda(\varphi,t))$ is a local diffeomorphism near
$[0,1]\times\R\times\{0\}$, and there is $t_1\in(0,t_0)$ such that every $g_\lambda$ is
injective on the collar $C_1=\{0\le t\le t_1\}$: otherwise there are $\lambda_n$ and points
$p_n\ne q_n$ with $t$-coordinates tending to zero and $g_{\lambda_n}(p_n)=g_{\lambda_n}(q_n)$;
for a subsequence $\lambda_n\to\lambda$, $p_n\to p$, $q_n\to q$ with $p,q\in S^1$ and
$g_\lambda(p)=g_\lambda(q)$, so $p=q$ because $g_\lambda|_{S^1}$ is injective, which
contradicts the local injectivity of $G$ near $(\lambda,p)$. Since $T_\lambda\ge0$ with
equality only for $t=0$, every $g_\lambda$ maps $C_1$ into $\bar D$, $S^1$ onto $S^1$, and
$G$ maps $[0,1]\times\{t<t_1\}$ onto a relatively open subset\/ $\mathcal O_1$ of
$[0,1]\times\bar D$. On\/ $\mathcal O_1$ the field $\hat V(\lambda,y)=(\partial_\lambda
g_\lambda)(g_\lambda^{-1}(y))$ is of class $C^\infty$, and it is tangent to $S^1$ at the
points of $S^1$, because $\partial_\lambda T_\lambda=T-t$ vanishes at $t=0$. Let $0<t_2<t_1$,
and let $\vartheta_1$ be a $C^\infty$ function on $[0,1]\times\bar D$ with support in\/
$\mathcal O_1$ which equals one on the compact set $G([0,1]\times C_2)$, $C_2=\{t\le t_2\}$.
The field $V=\vartheta_1\hat V$, extended by zero, is a $C^\infty$ field on $\bar D$
depending on $\lambda$, tangent to $S^1$; in the coordinates $(\varphi,t)$ its $t$-component
vanishes at $t=0$, so it has the form $t\,\hat v$ with $\hat v$ of class $C^\infty$, and
extending $\hat v$ and the $\varphi$-component across $S^1$ we obtain a field on a
neighbourhood of\/ $\bar D$ for which $S^1$ is invariant. Its flow $\Xi_\lambda$,
$0\le\lambda\le1$, maps $\bar D$ onto $\bar D$ and $D$ onto $D$. For $y\in C_2$ the curve
$\lambda\mapsto g_\lambda(y)$ stays in the set where $\vartheta_1=1$ and solves the
equation of the flow, so $\Xi_\lambda(y)=g_\lambda(y)$; in particular $\Xi_1=g$ on $C_2$. The
map $\Phi=F'\circ\Xi_1\circ F^{-1}$ has the required properties.
\end{proof}

\begin{lemma}[arcs in a rectangle]\label{lem:fp-arcs}
Let $Q=[q_1,q_2]\times[q_3,q_4]$, $\kappa>0$ with $8\kappa<\min(q_2-q_1,q_4-q_3)$, and
$Q_{2\kappa}=[q_1+2\kappa,q_2-2\kappa]\times[q_3+2\kappa,q_4-2\kappa]$. Let\/
$\mathfrak c_1$ be the graph $\{b=g(a)\}$ of a $C^\infty$ function $g$ on\/ $\R$ whose
values on $[q_1,q_2]$ lie in $(q_3+2\kappa,q_4-2\kappa)$, and let\/ $\mathfrak c_2\subset\R^2$
be the image of a proper $C^\infty$ embedding of\/ $\R$ such that
$\mathfrak c_2\setminus Q_{2\kappa}=\mathfrak c_1\setminus Q_{2\kappa}$. Then
there is a $C^\infty$ diffeomorphism\/ $\Upsilon$ of\/ $\R^2$ which is the identity outside a
compact subset of\/ $\Int Q$ and satisfies\/ $\Upsilon(\mathfrak c_1)=\mathfrak c_2$.
\end{lemma}

\begin{proof}
The set\/ $\mathfrak c_1\setminus Q_{2\kappa}$ consists of the two parts of the graph of $g$
over $a<q_1+2\kappa$ and over $a>q_2-2\kappa$, the \emph{common tails}; since\/
$\mathfrak c_2$ is a line whose intersection with $Q_{2\kappa}$ is compact and whose
remaining part consists of these two connected sets, $\mathfrak c_2\cap Q_{2\kappa}$ is an
arc.

\emph{Tubes.} Thus each $\mathfrak c_i$ consists of the two common tails
and of the arc $\mathfrak c_i\cap Q_{2\kappa}$ between
the points $p_L=(q_1+2\kappa,g(q_1+2\kappa))$ and $p_R=(q_2-2\kappa,g(q_2-2\kappa))$. Choose
regular $C^\infty$ parametrizations $\gamma_i:(-\tau_0,1+\tau_0)\to\R^2$ of the arcs of\/
$\mathfrak c_i$ between the points of the graph of $g$ over $a=q_1+\kappa/2$ and over
$a=q_2-\kappa/2$ such that $\gamma_i(0)=p_L$,
$\gamma_i(1)=p_R$, $\gamma_1=\gamma_2$ outside $[0,1]$ \textup{(}parametrization of the
graph by the angle near $p_L$, $p_R$\textup{)}, and $\gamma_i([0,1])=\mathfrak c_i\cap
Q_{2\kappa}$. Let $n_i$ be the unit normal obtained by rotating $\gamma_i'$ by $\pi/2$, and
$T_i(t,\nu)=\gamma_i(t)+\nu\,n_i(t)$. For small $\eta\in(0,\kappa/8)$ the maps $T_i$ are
$C^\infty$ embeddings of $(-\tau_0,1+\tau_0)\times(-2\eta,2\eta)$, and $T_1=T_2$ for
$t\notin[0,1]$. Let $U_i$ be their images and $\mathcal Z=\R^2\setminus[q_1+\kappa,q_2-\kappa]
\times[q_3+\kappa,q_4-\kappa]$, an open set. The points $T_i(t,\nu)$ with $t\in[0,1]$ lie
within $2\eta$ of $Q_{2\kappa}$, hence not in\/ $\mathcal Z$. Define $\Upsilon_0=T_2\circ
T_1^{-1}$ on $U_1$ and $\Upsilon_0=\id$ on\/ $\mathcal Z$; on $U_1\cap\mathcal Z$ both
definitions give the identity. The map $\Upsilon_0$ is injective on\/ $\mathcal N_0=U_1\cup
\mathcal Z$: if $y=T_1(t,\nu)\notin\mathcal Z$, then either $t\notin[0,1]$ and
$\Upsilon_0(y)=y\notin\mathcal Z$, or $t\in[0,1]$ and $\Upsilon_0(y)\in U_2\setminus\mathcal
Z$. So $\Upsilon_0$ is a $C^\infty$ diffeomorphism of\/ $\mathcal N_0$ onto $U_2\cup\mathcal
Z$, and $\Upsilon_0(\mathfrak c_1)=\mathfrak c_2$.

\emph{The tube of a graph.} Let $w=(1+g'^2)^{1/2}$. The point of the tube of\/
$\mathfrak c_1$ at the distance $\nu$ along the normal at the point $(a,g(a))$ is
$(a-\nu g'(a)/w(a),\ g(a)+\nu/w(a))$. Decreasing $\eta$ we may therefore assume that for\/
$|\nu|\le\eta$ the curve $\nu=\mathrm{const}$ of the tube is, over the interval
$[q_1+\frac58\kappa,q_2-\frac58\kappa]$, the graph of a function $g^\nu$ which is of class
$C^\infty$ in $(a,\nu)$, with $g^0=g$ and $\partial_\nu g^\nu>0$. Put $g^\pm=g^{\pm\eta}$.
Then $g^-<g<g^+$ on this interval, every point $(a,b)$ with $a$ in the interval and
$g^-(a)\le b\le g^+(a)$ lies in $U_1$, and for small $\eta$ the values of $g^\pm$ lie in
$(q_3+\frac32\kappa,q_4-\frac32\kappa)$.

\emph{Two regions.} Let
\begin{gather*}
 P^+=\bigl\{q_1+\tfrac34\kappa\le a\le q_2-\tfrac34\kappa,\
 g^+(a)\le b\le q_4-\tfrac12\kappa\bigr\},\\
 P^-=\bigl\{q_1+\tfrac34\kappa\le a\le q_2-\tfrac34\kappa,\
 q_3+\tfrac12\kappa\le b\le g^-(a)\bigr\},
\end{gather*}
and let $R^\pm_1\subset P^\pm$ be obtained from $P^\pm$ by rounding its four corners inside
the discs of radius $\frac18\kappa$ around them, so that the boundary\/ $\mathcal J^\pm_1$ of
$R^\pm_1$ is a $C^\infty$ curve. The set $R^\pm_1$ is the set of the points between the
graphs of two continuous functions over an interval; hence its interior is connected, the
complement of $R^\pm_1$ is connected, $\mathcal J^\pm_1$ is a $C^\infty$ Jordan curve, and
$\Int R^\pm_1$ is the bounded component of its complement. We note the following.
\begin{enumerate}[label=\textup{(\roman*)},leftmargin=*]
\item $R^+_1$ and $R^-_1$ are disjoint compact subsets of\/ $\Int Q$ which do not meet\/
$\mathfrak c_1$, because $g^-<g<g^+$.
\item $\mathcal J^\pm_1\subset\mathcal N_0$: the part of\/ $\mathcal J^\pm_1$ on the graph of
$g^\pm$ lies in $U_1$, and the rest of it consists of points with\/
$a<q_1+\kappa$, with $a>q_2-\kappa$, with $b>q_4-\kappa$ or with $b<q_3+\kappa$, which
belong to\/ $\mathcal Z$.
\item Every point which is not in\/ $\mathcal N_0$ lies in $\Int R^+_1\cup\Int R^-_1$.
Indeed, such a point $(a,b)$ is not in\/ $\mathcal Z$, so $q_1+\kappa\le a\le q_2-\kappa$
and $q_3+\kappa\le b\le q_4-\kappa$; its distance from the corners of $P^\pm$ is at least
$\frac14\kappa$; and it is not in $U_1$, so $b>g^+(a)$ or $b<g^-(a)$. In the first case it
is an interior point of $P^+$ and of $R^+_1$, in the second one of $R^-_1$.
\end{enumerate}
Let\/ $\mathcal J^\pm_2=\Upsilon_0(\mathcal J^\pm_1)$; these are $C^\infty$ Jordan curves in\/
$\Int Q$. Let $R^\pm_2$ be the closures of the bounded components of their complements;
they lie in\/ $\Int Q$, because the complement of\/ $\Int Q$ is connected and unbounded and
does not meet the curves.

\emph{The sides.} For a $C^\infty$ Jordan curve the two sides of the curve near a point of
it lie in different components of the complement, and the side which lies in the bounded
component depends continuously on the point \textup{(}the first step of the proof of
Lemma~\ref{lem:fp-disc}\textup{)}. Let $p_*$ be the middle point of the upper side
$b=q_4-\frac12\kappa$ of $P^+$. It belongs to\/ $\mathcal J^+_1$ and to\/ $\mathcal Z$,
where\/ $\Upsilon_0$ is the identity; so it belongs to\/ $\mathcal J^+_2$, and the two
curves coincide near it. All the other points of the two curves have $b\le
q_4-\frac12\kappa$: for\/ $\mathcal J^+_1$ this is clear, and the points of\/
$\mathcal J^+_2$ which are not points of\/ $\mathcal J^+_1$ are images of points of
$U_1\setminus\mathcal Z$, hence lie in $U_2\setminus\mathcal Z$, where $b\le q_4-\kappa$.
Therefore the vertical ray above $p_*$ does not meet the curves, the points above $p_*$
belong to the unbounded components, and for both curves the side below $p_*$ lies in the
bounded component. Thus\/ $\Upsilon_0$ maps the points of $R^+_1$ near $p_*$ into $R^+_2$.
The set of the points of\/ $\mathcal J^+_1$ near which\/ $\Upsilon_0$ maps $R^+_1$ into
$R^+_2$ is open and closed in\/ $\mathcal J^+_1$, by the continuity of the sides; so it is
the whole curve. The same holds for $R^-_1$, with the middle point of the lower side of
$P^-$. By compactness there is an open neighbourhood\/ $\mathcal N^\pm\subset\mathcal N_0$
of\/ $\mathcal J^\pm_1$, a finite union of discs around points of the curve, such that\/
$\Upsilon_0$ maps\/ $\mathcal N^\pm\cap R^\pm_1$ into $R^\pm_2$; the points of\/
$\mathcal N^\pm\cap\Int R^\pm_1$ are not on\/ $\mathcal J^\pm_1$, so their images are not
on\/ $\mathcal J^\pm_2$ and lie in $\Int R^\pm_2$. Lemma~\ref{lem:fp-collar}, applied
to\/ $\Upsilon_0$ on\/ $\mathcal N^\pm$, gives homeomorphisms $\Phi^\pm$ of\/ $R^\pm_1$ onto $R^\pm_2$,
diffeomorphisms of the interiors, which coincide with\/ $\Upsilon_0$ near\/
$\mathcal J^\pm_1$.

\emph{Gluing.} Put\/ $\Upsilon=\Phi^\pm$ on $R^\pm_1$ and\/ $\Upsilon=\Upsilon_0$ on
$\R^2\setminus(\Int R^+_1\cup\Int R^-_1)$, which lies in\/ $\mathcal N_0$ by \textup{(iii)};
the definition is correct by \textup{(i)}. This is a local
$C^\infty$ diffeomorphism of\/ $\R^2$, equal to the identity outside a compact subset of\/
$\Int Q$, and\/ $\Upsilon(\mathfrak c_1)=\Upsilon_0(\mathfrak c_1)=\mathfrak c_2$, because\/
$\mathfrak c_1$ does not meet $R^\pm_1$. It is a
diffeomorphism. Indeed, it is proper, so its image is open and closed, and it is onto. For
$y\in\R^2$ the fibre\/ $\Upsilon^{-1}(y)$ is finite, being compact and discrete; if
$x_1,\dots,x_n$ are its points and $W_i\ni x_i$ are disjoint open sets mapped
diffeomorphically onto open sets, then $\Upsilon(\R^2\setminus\bigcup W_i)$ is closed and
does not contain $y$, so every $y'$ near $y$ has exactly one preimage in each $W_i$ and no
other. Thus the number of preimages is locally constant. It equals one for $y$ outside
$Q$: the points of $R^\pm_1$ are mapped into $R^\pm_2\subset\Int Q$, the points of
$U_1\setminus\mathcal Z$ into $U_2\setminus\mathcal Z\subset Q$, and all the other points are
fixed.
\end{proof}

\begin{lemma}[a smooth arc in an open set]\label{lem:fp-polygon}
Let $O\subset\R^2$ be open, $\alpha_L<\alpha_R$, and suppose that $O$ contains a path from a
point with $a<\alpha_L$ to a point with $a>\alpha_R$. Then there is a $C^\infty$ embedding
$\mathfrak c_0:[0,1]\to O$ such that the angle $a$ of\/ $\mathfrak c_0(t)$ equals $\alpha_L$ for
$t=0$, $\alpha_R$ for $t=1$, lies in $(\alpha_L,\alpha_R)$ for $0<t<1$, and such that
$\mathfrak c_0$ is affine near $t=0$ and near $t=1$, with $a\circ\mathfrak c_0$ strictly
increasing there.
\end{lemma}

\begin{proof}
Covering the compact path by finitely many discs in $O$ we obtain a polygonal path in $O$
with the same end points. Moving its vertices slightly inside $O$ we may assume that the
vertices are distinct, that no three of them lie on one line, that no edge is vertical,
and that neither a vertex nor a common point of two edges lies on the lines $a=\alpha_L$,
$a=\alpha_R$. Then two adjacent edges are not collinear, and two edges which are not
adjacent have at most one common point. The union of the edges, subdivided at their
finitely many common points, is a finite graph, and a path in this graph between the two
end points which has the smallest number of edges of the graph passes through no point
twice. This is a simple polygonal path in $O$ none of whose edges is vertical. Its
vertices, the points at which its direction changes, are vertices of the original path or
points at which it passes from one edge of the original path to another; so none of them
lies on the two lines, and at each of them the incoming and the outgoing edge are not
collinear. Let $t_R$ be its first
parameter with $a=\alpha_R$ and $t_L$ the last parameter before $t_R$ with $a=\alpha_L$; the
part between them lies in $\alpha_L<a<\alpha_R$ except for its end points, which lie in the
interiors of edges. At every vertex $v$ of this part, with the unit directions $u_1$ of the
incoming and $u_2$ of the outgoing edge ($u_2\ne-u_1$), choose $r_v>0$ so small that the
discs $B(v,2r_v)$ are disjoint, lie in $O\cap\{\alpha_L<a<\alpha_R\}$ and meet the path
only in the two edges at $v$. Let $\beta_v$ be a $C^\infty$ function on $\R$ with values in
$[0,1]$, $\beta_v=0$ on $(-\infty,-r_v/2]$, $\beta_v(t)+\beta_v(-t)=1$, and replace the path
between $v-r_vu_1$ and $v+r_vu_2$ by
\[
 t\mapsto v-\Bigl(\int_t^{r_v}(1-\beta_v)\Bigr)u_1+\Bigl(\int_{-r_v}^t\beta_v\Bigr)u_2,
 \qquad|t|\le r_v .
\]
This curve coincides with the edges near its ends, has the nonvanishing velocity
$(1-\beta_v)u_1+\beta_vu_2$, is injective because at every $t$ one of the two coefficients is
strictly monotone, and lies in $B(v,2r_v)$ and in the parallelogram spanned by the two edges
at $v$, so it meets the rest of the path only at its ends. The result, reparametrized by
$[0,1]$, is the required embedding.
\end{proof}

\begin{lemma}[sweeping a thin strip]\label{lem:fp-area}
Let $\epsilon>0$ and $\iota_0<j_1<j_2<\alpha_L<\alpha_R<\iota_1$, put $I=[\iota_0,\iota_1]$,
$W=\iota_1-\iota_0$, $I_{\mathrm c}=[j_1,j_2]$, and let\/ $\mathfrak c_0:[0,1]\to\R^2$ be a
$C^\infty$ embedding as in Lemma~\textup{\ref{lem:fp-polygon}} whose image lies in
$[\alpha_L,\alpha_R]\times(0,\epsilon)$. Then there are numbers $\alpha_-\in(j_2,\alpha_L)$,
$\alpha_+\in(\alpha_R,\iota_1)$, $\mathfrak a\in(0,\epsilon W]$ and a $C^\infty$ map
$\gamma:\R\times I\to\R^2$, $\gamma_\xi=\gamma(\xi,\cdot)$, such that:
\begin{enumerate}[label=\textup{(\alph*)},leftmargin=*]
\item every $\gamma_\xi$ is an embedding; $\gamma_0(u)=(u,0)$ for all $u$, and
$\gamma_\xi(u)=(u,0)$ for $u\in[\iota_0,j_1]\cup[\alpha_+,\iota_1]$ and all $\xi$;
\item $\gamma_1(I)\cap([\alpha_L,\alpha_R]\times\R)=\mathfrak c_0([0,1])$;
\item for $0\le\xi\le1$: $\gamma_\xi(u)\in\{u\}\times[-4\mathfrak a/|I_{\mathrm c}|,0]$ for
$u\in I_{\mathrm c}$, $\gamma_\xi(u)=(u,0)$ for $j_2\le u\le\alpha_-$, and
$\gamma_\xi(u)\in[\alpha_-,\alpha_+]\times[0,\epsilon]$ for $u\in[\alpha_-,\alpha_+]$;
\item the function $k(\xi,u)=(db\wedge da)(\partial_\xi\gamma,\partial_u\gamma)$ satisfies
$\int_Ik(\xi,u)\,du=0$, and
\[
 D(\xi,u)=\int_{\iota_0}^uk(\xi,u')\,du'
\]
satisfies\/ $|D|\le2\mathfrak a$ everywhere and $D(\xi,u)=0$ for $u\in[\iota_0,j_1]\cup
[\alpha_+,\iota_1]$.
\end{enumerate}
\end{lemma}

The arc\/ $\mathfrak c_0$ may wind back and forth in the angle
\textup{(}Figure~\ref{fig:past-shift}\textup{)}; the bounds do not depend on
its shape.

\input{figures/fig-past-shift}

\begin{proof}
\emph{The full curve.} Near $t=1$ the arc is the graph of an affine function $\ell_R$ over
an interval $[\alpha_R-\delta_0,\alpha_R]$, and near $t=0$ the graph of an affine function
$\ell_L$ over $[\alpha_L,\alpha_L+\delta_0]$. Since $a(\mathfrak c_0(t))>\alpha_L$ for $t>0$
and $<\alpha_R$ for $t<1$, we may take $\delta_0$ so small that\/ $\mathfrak c_0\cap\{a\le
\alpha_L+\delta_0\}$ and\/ $\mathfrak c_0\cap\{a\ge\alpha_R-\delta_0\}$ are exactly these two
graphs. Choose $\delta_e\in(0,\frac12\min(\alpha_L-j_2,\iota_1-\alpha_R))$ such that $\ell_L$
and $\ell_R$ take values in $(0,\epsilon)$ on $[\alpha_L-\delta_e,\alpha_L]$ and
$[\alpha_R,\alpha_R+\delta_e]$, and a $C^\infty$ function $\beta_e:\R\to[0,1]$ equal to one
on $(-\infty,\frac13]$, positive on $(-\infty,\frac23)$ and zero on $[\frac23,\infty)$. Put
$\alpha_\mp=\alpha_{L,R}\mp\frac23\delta_e$, and let\/ $\mathfrak c$ be the union of\/
$\mathfrak c_0$ and of the graphs of $\ell_L(a)\beta_e((\alpha_L-a)/\delta_e)$ over
$a\le\alpha_L$ and of $\ell_R(a)\beta_e((a-\alpha_R)/\delta_e)$ over $a\ge\alpha_R$. It is
the image of a proper $C^\infty$ embedding of\/ $\R$, it coincides with the axis $b=0$
outside $(\alpha_-,\alpha_+)$, and\/ $\mathfrak c\cap\{a\in[\alpha_-,\alpha_+]\}\subset
[\alpha_-,\alpha_+]\times[0,\epsilon)$. Let $g_0$ be a $C^\infty$ function equal to the
function of\/ $\mathfrak c$ for $a\le\alpha_L+\frac12\delta_0$ and for
$a\ge\alpha_R-\frac12\delta_0$, equal to $\frac12\epsilon$ on
$[\alpha_L+\delta_0,\alpha_R-\delta_0]$, and a convex combination of these values in
between; then $0<g_0<\epsilon$ on $(\alpha_-,\alpha_+)$ and $g_0=0$ elsewhere.

\emph{The diffeomorphism.} Let $q_3>0$ be less than one half of the minimum of $b$ on\/
$\mathfrak c_0$ and of $g_0$ on $[\alpha_L,\alpha_R]$, let $q_4<\epsilon$ be greater than the
mean of $\epsilon$ and of the maxima of $b$ on\/ $\mathfrak c_0$ and of $g_0$, let
$Q=[\alpha_L+\frac14\delta_0,\alpha_R-\frac14\delta_0]\times[q_3,q_4]$, and let $\kappa>0$ be
so small that $2\kappa<\frac14\delta_0$, $8\kappa<\min(q_4-q_3,\alpha_R-\alpha_L-\frac12\delta_0)$
and that the values of $b$ on\/ $\mathfrak c_0$ and of
$g_0$ on $[\alpha_L,\alpha_R]$ lie in $(q_3+2\kappa,q_4-2\kappa)$. The graph\/
$\mathfrak c_1=\{b=g_0(a)\}$ and the curve\/ $\mathfrak c_2=\mathfrak c$ satisfy the
hypotheses of Lemma~\ref{lem:fp-arcs}: a point of either curve outside $Q_{2\kappa}$ has an
angle at most
$\alpha_L+\frac14\delta_0+2\kappa<\alpha_L+\frac12\delta_0$ or at least
$\alpha_R-\frac12\delta_0$, where the two curves are the same graph. The lemma gives a
diffeomorphism\/ $\Upsilon$, equal to the identity outside a compact subset of\/ $\Int Q$,
with\/ $\Upsilon(\mathfrak c_1)=\mathfrak c$; it maps $Q$ onto $Q$, and $\det D\Upsilon>0$, as
$\det D\Upsilon$ does not vanish and equals one far away.

\emph{The sweep.} Put $\gamma^0(t,u)=\Upsilon(u,t\,g_0(u))$, $(t,u)\in\R\times I$. Every
$\gamma^0_t$ is an embedding, $\gamma^0_0(u)=(u,0)$, $\gamma^0_t(u)=(u,0)$ for
$u\notin(\alpha_-,\alpha_+)$, and $\gamma^0_1(I)=\mathfrak c\cap\{a\in I\}$, since\/
$\Upsilon$ preserves $Q$ and is the identity outside it. For $0\le t\le1$ and
$u\in[\alpha_-,\alpha_+]$ the point $(u,tg_0(u))$ lies in $[\alpha_-,\alpha_+]\times
[0,\epsilon)$, and so does its image, because $Q$ lies in this set. Since
$\partial_t(u,tg_0)=(0,g_0)$ and $\partial_u(u,tg_0)=(1,tg_0')$,
\[
 k^0(t,u)=(db\wedge da)(\partial_t\gamma^0,\partial_u\gamma^0)
 =\det D\Upsilon(u,tg_0(u))\,g_0(u)\ \ge0 .
\]
Let $A(t)=\int_0^t\int_Ik^0\,du\,dt'$ and $\mathfrak a=A(1)$. The map $(t,u)\mapsto
\Upsilon(u,tg_0(u))$ is a diffeomorphism of $(0,1)\times(\alpha_-,\alpha_+)$ onto the image
under\/ $\Upsilon$ of\/ $\{0<b<g_0(a)\}$, with the Jacobian $k^0$; so $\mathfrak a$ is the area
of this image, which lies in $[\alpha_-,\alpha_+]\times[0,\epsilon]$. Hence $0<\mathfrak a\le
\epsilon(\alpha_+-\alpha_-)\le\epsilon W$; the bound does not involve $D\Upsilon$.

\emph{Reparametrization.} The function $\theta_r(t)=(A(t)+t\,\mathfrak a)/(2\mathfrak a)$
satisfies $\theta_r'\ge\frac12$, $\theta_r(0)=0$, $\theta_r(1)=1$; let $t_r$ be its inverse
and $F(\xi)=A(t_r(\xi))$. Then $F(0)=0$, $F(1)=\mathfrak a$ and
\[
 F'(\xi)=\frac{A'(t)}{\theta_r'(t)}=\frac{2\mathfrak a\,A'(t)}{A'(t)+\mathfrak a}\in
 [0,2\mathfrak a),\qquad t=t_r(\xi).
\]
Let $\gamma^1(\xi,u)=\gamma^0(t_r(\xi),u)$; its Jacobian $k^1=k^0(t_r(\xi),u)\,t_r'(\xi)$ is
nonnegative and $\int_Ik^1\,du=F'(\xi)$.

\emph{Compensation.} Let $\varpi\ge0$ be a $C^\infty$ function with support in $\Int
I_{\mathrm c}$, $\int\varpi=1$ and $\varpi\le2/|I_{\mathrm c}|$, and put
$\gamma(\xi,u)=\gamma^1(\xi,u)-(0,F(\xi)\varpi(u))$. On $I_{\mathrm c}$ we have
$\gamma^1(\xi,u)=(u,0)$, so $\gamma_\xi$ is there the graph of $-F(\xi)\varpi$, and
$k(\xi,u)=-F'(\xi)\varpi(u)$; elsewhere $k=k^1$. Hence $\int_Ik\,du=-F'+F'=0$. The values of
$D(\xi,\cdot)$ are $0$ on $[\iota_0,j_1]$, between $-F'$ and $0$ on $I_{\mathrm c}$, $-F'$ on
$[j_2,\alpha_-]$, between $-F'$ and $0$ on $[\alpha_-,\alpha_+]$, because $k^1\ge0$ there with
the integral $F'$, and $0$ on $[\alpha_+,\iota_1]$; so\/ $|D|\le F'\le2\mathfrak a$. The curve
$\gamma_\xi$ is an embedding: its part over $I_{\mathrm c}$ is a graph, and the rest of it has
angles outside $I_{\mathrm c}$, since\/ $\Upsilon$ maps points with angles in
$(\alpha_-,\alpha_+)$ to such points. Finally (b) holds because the part of
$\gamma_1(I)\setminus\gamma_1(I_{\mathrm c})$ with angles in $[\alpha_L,\alpha_R]$ is
$\mathfrak c\cap\{\alpha_L\le a\le\alpha_R\}=\mathfrak c_0([0,1])$, and (c) follows from
$0\le F\le\mathfrak a$ for $0\le\xi\le1$ and from the properties of\/ $\gamma^0$.
\end{proof}

\subsection{Moves in a model box}\label{ss:fp-model}
In this subsection $\R^4$ has the coordinates $(s,a,b,e)$ and the form $\omega_{\mathrm m}=
db\wedge da+de\wedge ds$. Hamiltonian vector fields are defined by $\iota_{X_H}\omega_{\mathrm
m}=-dH$, as in Definition~\ref{def:tt-ham}; thus $\dot s=\partial_eH$, $\dot a=\partial_bH$,
$\dot b=-\partial_aH$, $\dot e=-\partial_sH$. Let\/ $\Delta_0=\{b=e=0\}$. Fix a $C^\infty$
function $\varsigma:\R\to[0,1]$ with $\varsigma=0$ on $(-\infty,\frac3{10}]$, $\varsigma=1$ on
$[\frac7{10},\infty)$ and $0\le\varsigma'\le3$.

\begin{lemma}[the move of a plane]\label{lem:fp-model}
Let\/ $\mathsf B=(s_1,s_2)\times(a_1,a_2)\times(-\rho,\rho)^2$ and let $\gamma$, $D$,
$\mathfrak a$ be as in Lemma~\textup{\ref{lem:fp-area}}, with $a_1<\iota_0$, $\iota_1<a_2$.
Let $\chi:\R\to[0,1]$ be a $C^\infty$ function which vanishes outside a compact subset of\/
$(s_1,s_2)$, and suppose that the curves $\gamma_\xi$, $0\le\xi\le1$, lie in
$\R\times(-\frac12\rho,\frac12\rho)$ and that $2\mathfrak a\|\chi'\|_\infty<\frac12\rho$. For
$v\in\R$ let\/ $\iota_v:\R^2\to\R^4$ be given by
\[
 \iota_v(s,u)=\bigl(s,\ \gamma_\xi(u),\ \varsigma(v)\chi'(s)D(\xi,u)\bigr),\quad
 \xi=\varsigma(v)\chi(s),\qquad(u\in I),
\]
and $\iota_v(s,u)=(s,u,0,0)$ for $u\notin I$, and let\/ $\Delta_v=\iota_v(\R^2)$. Then there is
a $C^\infty$ function $H$ on\/ $\R\times\R^4$ with support in $[\frac14,\frac34]\times\mathsf K$
for a compact set\/ $\mathsf K\subset\mathsf B$, with\/ $|H|\le7\mathfrak a$, whose flow
$\phi^v=\phi^H_{0,v}$ satisfies $\phi^v(\Delta_0)=\Delta_v$ for all $v$.
\end{lemma}

\begin{proof}
\emph{The surfaces.} By Lemma~\ref{lem:fp-area}\,(a), (d) the two formulas agree near
$u=\iota_0$ and $u=\iota_1$, so $\iota_v$ is of class $C^\infty$ in $(v,s,u)$. It is an
embedding: it preserves $s$, and for fixed $s$ the map $u\mapsto\gamma_\xi(u)$ is an
embedding. Let\/ $\mathsf K_L=\operatorname{supp}\chi\times[j_1,\alpha_+]$. Outside\/
$\mathsf K_L$ we have $\iota_v=\iota_0$, since $\chi=\chi'=0$ outside $\operatorname{supp}\chi$
and $\gamma_\xi(u)=(u,0)$, $D=0$ for $u\notin(j_1,\alpha_+)$. By the assumptions and
Lemma~\ref{lem:fp-area}\,(d), $\iota_v(\mathsf K_L)$ lies in the compact set\/
$\mathsf K_0=\operatorname{supp}\chi\times I\times[-\frac12\rho,\frac12\rho]^2\subset\mathsf B$.
Write $\xi'=\partial_s\xi=\varsigma\chi'$ and $e=\varsigma\chi'D$. Then
\[
 \omega_{\mathrm m}(\partial_s\iota_v,\partial_u\iota_v)=\xi'\,k(\xi,u)-\partial_ue
 =\varsigma\chi'k-\varsigma\chi'\,\partial_uD=0 ,
\]
so every\/ $\Delta_v$ is Lagrangian. Let $V_v=\partial_v\iota_v$; then
$V_v=(0,\varsigma'\chi\,\partial_\xi\gamma,\varsigma'\chi'D+\varsigma\varsigma'\chi\chi'\,
\partial_\xi D)$ and
\[
 \omega_{\mathrm m}(V_v,\partial_u\iota_v)=\varsigma'\chi\,k,\qquad
 \omega_{\mathrm m}(V_v,\partial_s\iota_v)=\varsigma'\chi'D+\varsigma\varsigma'\chi\chi'\,
 \partial_\xi D .
\]
For $h_v(s,u)=-\varsigma'(v)\chi(s)D(\xi,u)$ this says $\iota_v^*(\iota_{V_v}\omega_{\mathrm m})
=-dh_v$, since $\partial_uD=k$. The function $h$ vanishes outside $[\frac3{10},\frac7{10}]\times
\mathsf K_L$, and\/ $|h|\le3\cdot2\mathfrak a$ by Lemma~\ref{lem:fp-area}\,(d).

\emph{The Hamiltonian.} The set\/ $\mathcal N=\{(v,\iota_v(p)):v\in\R,\ p\in\R^2\}$ is a closed
embedded submanifold of\/ $\R\times\R^4$, since $(v,p)\mapsto(v,\iota_v(p))$ is a proper
injective immersion. By \cite[Lemma~5.34]{Lee13} the function $(v,\iota_v(p))\mapsto h_v(p)$
has a $C^\infty$ extension $\tilde H$ to\/ $\R\times\R^4$. Let $T:\R\to\R$ be $C^\infty$ with
$T(y)=y$ for\/ $|y|\le6\mathfrak a$ and\/ $|T|\le7\mathfrak a$; let $\vartheta_2$ be a $C^\infty$
function on\/ $\R^4$ with values in $[0,1]$, equal to one on\/ $\mathsf K_0$ and with compact
support\/ $\mathsf K$ in\/ $\mathsf B$; and let $\hat\varsigma$ be a $C^\infty$ function of $v$
with values in $[0,1]$, support in $[\frac14,\frac34]$ and $\hat\varsigma=1$ on
$[\frac3{10},\frac7{10}]\supset\operatorname{supp}\varsigma'$. Put
$H=\hat\varsigma(v)\,\vartheta_2(x)\,T(\tilde H(v,x))$. Then $|H|\le7\mathfrak a$, and
$H(v,\iota_v(p))=h_v(p)$ for all $(v,p)$: for $p\in\mathsf K_L$ and
$v\in\operatorname{supp}\varsigma'$ all three factors act trivially, and otherwise both sides
vanish.

\emph{The flow.} Let $p\in\R^2$, $v\in\R$, and $\upsilon\in T_p\R^2$. By the last identity,
$\omega_{\mathrm m}(X_H-V_v,d\iota_v\upsilon)=-dH(d\iota_v\upsilon)+dh_v(\upsilon)=0$ at
$\iota_v(p)$. Since\/
$\Delta_v$ is Lagrangian, $X_H(\iota_v(p))-V_v(p)$ is tangent to\/ $\Delta_v$; so it equals
$d\iota_v(\zeta_v(p))$ for a unique vector field $\zeta_v$ on\/ $\R^2$, which is of class
$C^\infty$ in $(v,p)$ and vanishes outside the compact set $\mathsf K_L\cup\iota_0^{-1}(\mathsf
K)$. Let $P_v$ be the flow of $\zeta_v$ on\/ $\R^2$ from $v=0$. For $p\in\R^2$ the curve
$v\mapsto\iota_v(P_v(p))$ has the velocity $V_v+d\iota_v\zeta_v=X_H$ and starts at $\iota_0(p)$;
so $\phi^v(\iota_0(p))=\iota_v(P_v(p))$, and $\phi^v(\Delta_0)=\Delta_v$ since $P_v$ is
bijective.
\end{proof}

\begin{lemma}[flows of approximating fields]\label{lem:fp-flows}
Let $X$ be the space of Section~\textup{\ref{ss:tt-setting}}, $\mathsf K\subset X$ compact,
and let $Y_n$, $n=0,1,2,\dots$, be continuous time-dependent vector fields on $X$, $0\le
v\le1$, which vanish outside $[0,1]\times\mathsf K$, such that $Y_n\to Y_0$ uniformly and that
for every $n$ the solutions of\/ $\dot x=Y_n(v,x)$ are unique. Then the solutions exist on
$[0,1]$, and their flows $\phi^v_n$ from $v=0$ satisfy $\phi^v_n(x)\to\phi^v_0(x)$ uniformly
in $(v,x)\in[0,1]\times X$.
\end{lemma}

\begin{proof}
The fields are bounded, so solutions exist on $[0,1]$ by Peano's theorem
\cite[Chapter~II]{Hartman02}. A point outside\/ $\mathsf K$ is fixed by all the flows, since
the constant curve is a solution. Suppose the assertion is false: there are $\eta>0$,
$n_i\to\infty$ and $(v_i,x_i)$ with $\dist(\phi^{v_i}_{n_i}(x_i),\phi^{v_i}_0(x_i))\ge\eta$;
then $x_i\in\mathsf K$, and we may assume $x_i\to x$, $v_i\to v$. The curves
$y_i=\phi^{\,\cdot}_{n_i}(x_i)$, lifted to the universal covering, are equicontinuous and
bounded, so by the Arzel\`a--Ascoli theorem a subsequence converges uniformly to a curve $y$;
since $Y_{n_i}\to Y_0$ uniformly and $Y_0$ is uniformly continuous, $y(v)=x+\int_0^vY_0(v',
y(v'))\,dv'$, so $y=\phi^{\,\cdot}_0(x)$ by uniqueness. The same argument with $Y_0$ in place
of $Y_{n_i}$ shows that $\phi^{\,\cdot}_0(x_i)\to\phi^{\,\cdot}_0(x)$ uniformly along a
subsequence. Hence both $\phi^{v_i}_{n_i}(x_i)$ and $\phi^{v_i}_0(x_i)$ tend to
$\phi^v_0(x)$, a contradiction.
\end{proof}

For a Lipschitz function $\psi$ of period one and $\sigma\in\{1,-1\}$ let
\[
 \mathfrak s_\psi(s,a,b,e)=\bigl(s,\ \sigma a,\ \psi(\sigma a)+\sigma b,\ e\bigr),
\]
a bi-Lipschitz homeomorphism of\/ $\R^4$ onto itself, with the inverse
$(s,\theta,r,e)\mapsto(s,\sigma\theta,\sigma(r-\psi(\theta)),e)$. If $\psi$ is of class
$C^\infty$, $\mathfrak s_\psi$ is a diffeomorphism and $\mathfrak s_\psi^*(dr\wedge d\theta+de
\wedge ds)=\omega_{\mathrm m}$, because $dr\wedge d\theta=(\psi'\,d\theta+\sigma\,db)\wedge
\sigma\,da=db\wedge da$. For Lipschitz $\psi$ it is only a homeomorphism: the
\emph{straightening} of the height $r-\psi(\theta)$.

\begin{lemma}[smoothing of a conjugated move]\label{lem:fp-conj}
Let\/ $\mathfrak B$ be an embedded box with the box map $\beta$, let\/ $\mathsf B=\mathfrak
s_\psi^{-1}(\mathfrak B)$, and let $H$ be a $C^\infty$ function on\/ $\R\times\R^4$ with
support in $[\frac14,\frac34]\times\mathsf K$, $\mathsf K\subset\mathsf B$ compact, with the
flow $\phi^v$. Let $G^v=\beta\circ\mathfrak s_\psi\circ\phi^v\circ\mathfrak s_\psi^{-1}\circ
\beta^{-1}$ on $\beta(\mathfrak B)$ and $G^v=\id$ on $X_\mu\setminus\beta(\mathfrak s_\psi
(\mathsf K))$. Then $G^v$ is a homeomorphism of $X_\mu$, continuous in $(v,x)$, and for every
$\eta>0$ there is a Hamiltonian $H'$ on $[0,1]$ on $X_\mu$
\textup{(}Definition~\textup{\ref{def:tt-ham})} with\/ $\|H'(v,\cdot)\|_\infty\le\sup_{v'}
\|H(v',\cdot)\|_\infty$ for all $v$ and\/ $\dist(\phi^{H'}_{0,v}(x),G^v(x))\le\eta$ for all
$(v,x)\in[0,1]\times X_\mu$.
\end{lemma}

\begin{proof}
The flow $\phi^v$ is the identity outside\/ $\mathsf K$ and maps\/ $\mathsf K$ onto itself, so
the two definitions of $G^v$ agree on the overlap, and $G^v$ is a homeomorphism continuous in
$(v,x)$.

\emph{Smoothing of $\psi$.} Let $\psi_k$ be the convolutions of $\psi$ with smooth kernels of
radius $1/k$; they are $C^\infty$, of period one and $\|\psi_k-\psi\|_\infty\to0$. Let
$\mathfrak B'\subset\mathfrak B$ be an open set with compact closure in\/ $\mathfrak B$ which
contains the compact set $\mathfrak s_\psi(\mathsf K)$ with a neighbourhood. For large $k$,
$\mathfrak s_{\psi_k}(\mathsf K)\subset\mathfrak B'$, and $G^v_k=\beta\circ\mathfrak s_{\psi_k}
\circ\phi^v\circ\mathfrak s_{\psi_k}^{-1}\circ\beta^{-1}$ on $\beta(\mathfrak B)$, $G^v_k=\id$
elsewhere, is well defined. The maps $\mathfrak s_{\psi_k}\phi^v\mathfrak s_{\psi_k}^{-1}$ and
$\mathfrak s_\psi\phi^v\mathfrak s_\psi^{-1}$ of\/ $\R^4$ are the identity outside
$\mathfrak B'$, and they converge to each other uniformly in $(v,y)$: indeed
$|\mathfrak s_{\psi_k}^{\pm1}-\mathfrak s_\psi^{\pm1}|\le\|\psi_k-\psi\|_\infty$, $\mathfrak
s_\psi$ is Lipschitz, and $\phi^v$ is uniformly continuous on $[0,1]\times\R^4$, being the
identity outside a compact set. Since $\beta$ is uniformly continuous on\/ $\overline{\mathfrak
B'}$, $G^v_k\to G^v$ uniformly on $[0,1]\times X_\mu$.

\emph{The Hamiltonian of $G_k$.} Let $\mathsf B_k=\mathfrak s_{\psi_k}^{-1}(\mathfrak B)$, an
open set which contains\/ $\mathsf K$ for large $k$. The map $\mathcal F_k=\beta\circ\mathfrak
s_{\psi_k}$ is a $C^1$ diffeomorphism of\/ $\mathsf B_k$ onto $\beta(\mathfrak B)$ with
$\mathcal F_k^*\omega_X=\omega_{\mathrm m}$ \textup{(}Lemma~\ref{lem:fp-box}\,(a)\textup{)}. Let
$K_k=H\circ\mathcal F_k^{-1}$ on $\beta(\mathfrak B)$, extended by zero; it is of class $C^1$
on\/ $\R\times X_\mu$, and its Hamiltonian field is the continuous field $Y_0=(\mathcal
F_k)_*X_H$, because $\mathcal F_k$ preserves the forms. The solutions of\/ $\dot x=Y_0$ are
unique: on the open set $\beta(\mathfrak B)$ a solution is mapped by $\mathcal F_k^{-1}$ to a
solution of the smooth field $X_H$, on the open set $X_\mu\setminus\mathcal F_k(\mathsf K)$
the field vanishes,
and uniqueness is a local property. Hence the flow of $Y_0$ is $G^v_k$.

\emph{Mollification.} Let $K_{k,n}$ be the convolution of $K_k$, in the variables $(v,x)$ of
$\R\times\R^4$, with a smooth kernel of radius $1/n$. For large $n$ it is a Hamiltonian on
$[0,1]$ in the sense of Definition~\ref{def:tt-ham}, $\|K_{k,n}(v,\cdot)\|_\infty\le
\sup_{v'}\|H(v',\cdot)\|_\infty$, and its Hamiltonian field $Y_n$ is the convolution of $Y_0$,
so $Y_n\to Y_0$ uniformly, with supports in a fixed compact set. By
Lemma~\ref{lem:fp-flows} the flows of $K_{k,n}$ converge uniformly to $G^v_k$ as
$n\to\infty$. Taking first $k$ and then $n$ large we obtain $H'=K_{k,n}$.
\end{proof}

\subsection{The local moves}\label{ss:fp-moves}

\begin{proposition}[local moves]\label{prop:fp-moves}
Assume the hypotheses of Theorem~\textup{\ref{thm:fp-transfer}} and that $(\gamma_P,\gamma_Q)$
is not a transfer pair. Let $K$, $\Gamma$, $\mathfrak V$ be as in
Section~\textup{\ref{ss:fp-setting}}, suppose $Z=A_-(\Gamma)\cap A_+(\Gamma)\ne\varnothing$,
and let $\mu$, $\mathsf N$, $Z_\nu$, $\beta^\pm_\nu$, $\mathfrak B^\pm_\nu$, $V_\nu$, $U_\nu$,
$O_\nu$, $\mathsf E_\nu$ be given by Proposition~\textup{\ref{prop:fp-cover}} for\/ $\Gamma$.
Then for every $\nu\in\mathsf N$ and every $\eta>0$ there are Hamiltonians $H_-$, $H_+$ on
$[0,1]$ on $X_\mu$, with the flows $\phi_{\pm,v}=\phi^{H_\pm}_{0,v}$, such that:
\begin{enumerate}[label=\textup{(\alph*)},leftmargin=*]
\item $\|H_\pm(v,\cdot)\|_\infty\le\eta$ for $0\le v\le1$;
\item $\dist(\phi_{\pm,v}(\sigma),A_\pm)\le\eta$ for all $\sigma\in A_\pm$ and $0\le v\le1$;
\item $\phi_{-,1}(A_-)\cap\phi_{+,1}(A_+)\cap\overline U_\nu=\varnothing$.
\end{enumerate}
\end{proposition}

\begin{proof}
Fix $\nu$ and $\eta$, and write $\beta^\pm$, $\mathfrak B^\pm$, $\mathsf E$ for $\beta^\pm_\nu$,
$\mathfrak B^\pm_\nu$, $\mathsf E_\nu$. In the model coordinates we use
$\mathfrak s_\psi$ with $\sigma=\sigma_\Gamma$, so that the model height
$b=\sigma_\Gamma(r-\psi(\theta))$ is positive exactly above\/ $\Gamma$. We construct first
two \emph{limit moves} $G_{-,v}$, $G_{+,v}$, which are continuous families of homeomorphisms
of $X_\mu$, and then smooth them by Lemma~\ref{lem:fp-conj}.

\emph{Step 1: the data of the past box.} Let\/ $\mathfrak B^-=\mathfrak B(s_1,s_2;\theta_1,
\theta_2;\rho_0)$ and\/ $\mathsf B=\mathfrak s_\psi^{-1}(\mathfrak B^-)=(s_1,s_2)\times
(a_1,a_2)\times(-\rho_0,\rho_0)^2$, where $(a_1,a_2)=(\theta_1,\theta_2)$ if
$\sigma_\Gamma=1$ and $(a_1,a_2)=(-\theta_2,-\theta_1)$ if $\sigma_\Gamma=-1$, since the model
angle is $a=\sigma_\Gamma\theta$. The working part corresponds to the times
$(s_1+2d,s_2-2d)$ and the angles $(a_1+2,a_2-2)$ of the model. Put
\[
 \iota_0=a_1+\tfrac14,\quad I_{\mathrm c}=[a_1+\tfrac12,a_1+1],\quad
 \alpha_L=a_1+\tfrac32,\quad\alpha_R=a_2-\tfrac32,\quad\iota_1=a_2-\tfrac14,
 \quad W=\iota_1-\iota_0 ,
\]
and let $\chi:\R\to[0,1]$ be a $C^\infty$ function equal to one on $[s_1+d,s_2-d]$ and to zero
outside $(s_1+\frac d2,s_2-\frac d2)$, with\/ $|\chi'|\le4/d$. These data depend only on the
box. Let $\omega_-$ be a modulus of continuity of\/ $\beta^-\circ\mathfrak s_\psi$ on the
compact set $[s_1+\frac d2,s_2-\frac d2]\times I\times[-\frac12\rho_0,\frac12\rho_0]^2$. Choose
$\epsilon>0$ with
\[
 9W\epsilon<\tfrac12\rho_0,\qquad 8W\epsilon/d<\tfrac12\rho_0,\qquad 7W\epsilon\le\eta,
 \qquad\omega_-\bigl((9+8/d)W\epsilon\bigr)\le\tfrac12\eta .
\]

\emph{Step 2: the allowed arc.} Let\/ $\mathfrak V_\epsilon$ be the set of the points $(a,b)$
with $0<b<\epsilon$ for which the point $(\sigma_\Gamma a,\psi(\sigma_\Gamma a)+\sigma_\Gamma
b)$, taken modulo $(1,0)$, lies in\/ $\mathfrak V\setminus\mathsf E$; it is open. By \ref{br-B4}
there is a simple closed curve $C_\epsilon\subset\mathfrak V\setminus\mathsf E$, not contractible
in\/ $\T\times\R$, whose points $(\theta,r)$ satisfy $|r-\psi(\theta)|<\epsilon$; moreover
$\sigma_\Gamma(r-\psi(\theta))>0$ at these points, since\/ $\mathfrak V\subset\mathfrak U_+$.
A lift to the plane of a parametrization of $C_\epsilon$ satisfies $c(t+1)=c(t)+(n,0)$ with an
integer $n\ne0$, by \ref{br-B4}; so its image under $\mathfrak s_\psi^{-1}$,
restricted to the plane of $(a,b)$, is a path in\/ $\mathfrak V_\epsilon$ along which $a$
takes all real values.
Lemma~\ref{lem:fp-polygon} gives a $C^\infty$ embedding $\mathfrak c_0:[0,1]\to\mathfrak
V_\epsilon$ with the properties stated there for $\alpha_L$, $\alpha_R$; its image lies in
$[\alpha_L,\alpha_R]\times(0,\epsilon)$.

\emph{Step 3: the limit move of the past side.} Lemma~\ref{lem:fp-area} for $\epsilon$,
$\iota_0<j_1<j_2<\alpha_L<\alpha_R<\iota_1$ and\/ $\mathfrak c_0$ gives $\gamma$, $D$ and
$\mathfrak a\le\epsilon W$. By its part (c), with $|I_{\mathrm c}|=\frac12$ and $W\ge1$, the
curves $\gamma_\xi$, $0\le\xi\le1$, lie in $\R\times[-8W\epsilon,\epsilon]$, and $2\mathfrak
a\|\chi'\|_\infty\le8W\epsilon/d$. By the choice of $\epsilon$, Lemma~\ref{lem:fp-model}
applies with $\rho=\rho_0$ and gives a Hamiltonian $H^{\mathrm m}_-$ with\/
$|H^{\mathrm m}_-|\le7\mathfrak a\le\eta$ and the flow $\phi^v_-$, $\phi^v_-(\Delta_0)=\Delta_v$.
Let $G_{-,v}$ be the homeomorphisms of Lemma~\ref{lem:fp-conj} for $\beta^-$ and $H^{\mathrm
m}_-$. By Lemma~\ref{lem:fp-box}\,(b), $A_-\cap\beta^-(\mathfrak B^-)=\beta^-\mathfrak s_\psi
(\Delta_0\cap\mathsf B)$; since $G_{-,v}$ maps $\beta^-(\mathfrak B^-)$ onto itself and is the
identity elsewhere,
\begin{equation}\label{eq:fp-past}
 G_{-,v}(A_-)\cap\beta^-(\mathfrak B^-)=\beta^-\mathfrak s_\psi(\Delta_v\cap\mathsf B),\qquad
 G_{-,v}(A_-)\setminus\beta^-(\mathfrak B^-)=A_-\setminus\beta^-(\mathfrak B^-).
\end{equation}
\emph{(3a) Closeness.} A point of\/ $\Delta_v\cap\mathsf B$ which is not on $\Delta_0$ is of
the form $y=(s,a,b,e)=\iota_v(s,u)$ with $s\in[s_1+\frac d2,s_2-\frac d2]$, $u\in I$,
$|b|\le8W\epsilon$ and\/ $|e|\le2\mathfrak a\|\chi'\|_\infty\le8W\epsilon/d$; the point
$(s,a,0,0)$ lies in the same compact set and $\beta^-\mathfrak s_\psi(s,a,0,0)\in A_-$. Hence
$\dist(G_{-,v}(\sigma),A_-)\le\omega_-((9+8/d)W\epsilon)\le\frac12\eta$ for $\sigma\in A_-$.

\emph{(3b) The final image near the piece.} Let $m\in G_{-,1}(A_-)\cap\overline O_\nu$. Since
$\overline O_\nu\subset\beta^-(\mathfrak B^{-,\mathrm w})$, by \eqref{eq:fp-past}
$m=\beta^-\mathfrak s_\psi(y)$ with $y\in\Delta_1$ whose model time lies in
$(s_1+2d,s_2-2d)$, where $\chi=1$ and $\chi'=0$, and whose model angle lies in
$(a_1+2,a_2-2)\subset(\alpha_L,\alpha_R)$. So $y=(s,\gamma_1(u),0)$ with $u\in I$ and, by
Lemma~\ref{lem:fp-area}\,(b), $\gamma_1(u)\in\mathfrak c_0([0,1])\subset\mathfrak V_\epsilon$.
Thus
\begin{equation}\label{eq:fp-allowed}
 m=\beta^-(s,x_-,0)\quad\text{with }x_-\bmod(1,0)\in\mathfrak V\setminus\mathsf E :
\end{equation}
the final image of the past side lies, in\/ $\overline O_\nu$, on the genuine past side, and
all its past labels are allowed.

\emph{Step 4: the remaining meetings.} Let $C=G_{-,1}(A_-)\cap A_+\cap\overline U_\nu$, a
compact set. Let $m\in C$. By \eqref{eq:fp-allowed} and Lemma~\ref{lem:fp-box}\,(b),
$m=\beta^-(s_-,x_-,0)=\beta^+(s_+,x_+,0)$ with $x_-\bmod(1,0)\in\mathfrak V\setminus\mathsf E$
and $x_+\in\tilde\Gamma$. So $m\in\mathfrak M_\nu$, and by Lemma~\ref{lem:fp-box}\,(d) and
\eqref{eq:fp-invariant} the point $\hat w=\ell_{\beta^-}(m)\in\tilde\fM^\circ$ has
$\pi_-(\hat w)\in\mathfrak V$ and $\pi_+(\hat w)\in\Gamma$. By
Corollary~\ref{cor:br-prohibition}, $\hat w\in\Sigma$. If\/ $\hat w\in\Sigma_0$, then $x_-\bmod
(1,0)\in\mathsf E$ by the definition of\/ $\mathsf E$ in Proposition~\ref{prop:fp-cover}\,(iv),
which is not the case. Hence $\hat w\in\Sigma\setminus\Sigma_0$, and Lemma~\ref{lem:fp-fold}
gives a sign $\varepsilon(m)=\varepsilon(\hat w)$ and a neighbourhood $N_{\hat w}$. Let\/
$\mathfrak M^\circ$ be the set of the points of $N^\mu_-\cap N^\mu_+$ in $\beta^-(\mathfrak
B^-)\cap\beta^+(\mathfrak B^+)$; it contains $C$, because the points of $C$ lie on
$N^\mu_-\cap N^\mu_+$, as we have just seen, and in $\overline U_\nu\subset\overline O_\nu
\subset\beta^-(\mathfrak B^-)\cap\beta^+(\mathfrak B^+)$. By
Lemma~\ref{lem:fp-box}\,(c), (d), $\ell_{\beta^-}$ maps\/ $\mathfrak M^\circ$
continuously into\/ $\tilde\fM^\circ$, and it is a local homeomorphism of\/ $\mathfrak M^\circ$
onto open subsets of\/ $\tilde\fM^\circ$: if $O\subset\beta^-(\mathfrak B^-)\cap
\beta^+(\mathfrak B^+)$ is a neighbourhood as in Lemma~\ref{lem:fp-box}\,(c) for $\beta^-$,
then $\ell_{\beta^-}$ maps $\mathfrak M^\circ\cap O=O\cap N^\mu_-\cap N^\mu_+$ homeomorphically
onto $\ell_{\beta^-}(O)\cap\hat N_-\cap\hat N_+$, which is open in $\hat N_-\cap\hat N_+$ and
contained in the open subset $\tilde\fM^\circ$ of this set, by
Lemma~\ref{lem:fp-box}\,(d). Hence, by the continuity at $m$, there is an open set
$O'_m\ni m$ in $X_\mu$ such that $\ell_{\beta^-}$ maps $\mathfrak M^\circ\cap O'_m$
homeomorphically onto an open subset of\/ $\tilde\fM^\circ$ contained in $N_{\hat w}$.

\emph{The sign is locally constant on $C$.} Let $m,m'\in C$ with $m'\in O'_m$. The set
$\ell_{\beta^-}(\mathfrak M^\circ\cap O'_m\cap O'_{m'})$ is an open neighbourhood of
$\ell_{\beta^-}(m')$ in\/ $\tilde\fM^\circ$, contained in $N_{\hat w}\cap N_{\hat w'}$, so it
contains points off\/ $\Sigma$, and the future labels of these points lie in\/
$\mathfrak U_{\varepsilon(m)}$ and in\/ $\mathfrak U_{\varepsilon(m')}$. Hence
$\varepsilon(m')=\varepsilon(m)$. Thus $C=C_+\sqcup C_-$ with $C_\pm=\{\varepsilon=\pm\}$
open, hence closed, in $C$, and compact. For $m\in C_\pm$ let $O_m$ be the intersection of
$O'_m$ with the open ball of radius $\frac13\dist(C_+,C_-)$ about $m$ \textup{(}$O_m=O'_m$ if
one of the sets $C_\pm$ is empty\textup{)}, and put $O_\pm=\bigcup_{m\in C_\pm}O_m$. Then
$O_+\cap O_-=\varnothing$, and every point $m''\in\mathfrak M^\circ\cap O_\pm$ satisfies
\begin{equation}\label{eq:fp-sign}
 \pi_+\bigl(\ell_{\beta^-}(m'')\bigr)\in\mathfrak U_\pm\cup\Gamma .
\end{equation}

\emph{Step 5: the limit move of the future side.} Let\/ $\mathsf B^+=\mathfrak s_\psi^{-1}
(\mathfrak B^+)$ and $\mathsf K_\pm=\mathfrak s_\psi^{-1}((\beta^+)^{-1}(C_\pm))$, compact
subsets of
the model of the working part. Let $\delta_\zeta>0$ be so small that the closed
$2\delta_\zeta$-neighbourhoods of $\mathsf K_\pm$ lie in\/ $\mathsf B^+$ and are disjoint, and let
$\zeta_\pm$ be $C^\infty$ functions with values in $[0,1]$, equal to one on the closed
$\delta_\zeta$-neighbourhood of $\mathsf K_\pm$ and with support in the
$2\delta_\zeta$-neighbourhood
\textup{(}$\zeta_\pm=0$ if $C_\pm=\varnothing$\textup{)}. For $0<\tau<\frac14\delta_\zeta$ let
\[
 H^{\mathrm m}_+(v,y)=-\varsigma'(v)\bigl(\tau_+\zeta_+(y)+\tau_-\zeta_-(y)\bigr)\,a,\qquad
 \tau_+=-\tau,\quad\tau_-=\tau ,
\]
where $a$ is the model angle. The sign of the shift is opposite to the sign $\varepsilon$
of the meetings fixed in Step~4: the
meetings of $C_+$ have future labels above or on\/ $\Gamma$ nearby, and the future side is
moved down there. Where $\zeta_\pm=1$ the field is $\dot b=\varsigma'(v)\tau_\pm$, $\dot s=
\dot a=\dot e=0$. Hence, if $y$ lies in the $\frac14\delta_\zeta$-neighbourhood of
$\mathsf K_\pm$, the
backward path of the flow $\phi^v_+$ from $v=1$ stays in the $\frac12\delta_\zeta$-neighbourhood
and
\begin{equation}\label{eq:fp-shift}
 (\phi^1_+)^{-1}(y)=y-(0,0,\tau_\pm,0).
\end{equation}
Moreover the displacement of every point by $\phi^v_+$, $0\le v\le1$, is at most
$\tau\,C_1$, since $\int\varsigma'=1$, and $|H^{\mathrm m}_+|\le3\tau\,C_2$, where $C_1$,
$C_2$ are bounds for the
gradients of $a\zeta_\pm$ and for $|a|$ on the supports, which do not depend on $\tau$. Let
$G_{+,v}$ be the homeomorphisms of Lemma~\ref{lem:fp-conj} for $\beta^+$ and $H^{\mathrm m}_+$.

\emph{Step 6: no meetings of the limit moves in $\overline U_\nu$.} Let
$W'_\pm=\beta^+\mathfrak s_\psi(\{\dist(\cdot,\mathsf K_\pm)<\frac14\delta_\zeta\})\cap O_\pm$,
an open
neighbourhood of $C_\pm$. The compact set $C'=G_{-,1}(A_-)\cap(\overline U_\nu\setminus(W'_+
\cup W'_-))$ does not meet $A_+$, since $G_{-,1}(A_-)\cap A_+\cap\overline U_\nu=C\subset W'_+
\cup W'_-$; let $\delta_1>0$ be its distance from $A_+$ \textup{(}$\delta_1=1$ if
$C'=\varnothing$\textup{)}. By the bound for the displacement and the uniform continuity of\/
$\beta^+\mathfrak s_\psi$ on compact subsets of\/ $\mathsf B^+$, for small $\tau$
\begin{equation}\label{eq:fp-future-close}
 \dist(G_{+,v}(\sigma),\sigma)<\min\bigl(\delta_1,\tfrac12\eta\bigr)\qquad(\sigma\in X_\mu,\
 0\le v\le1),
\end{equation}
and we fix such a $\tau$ with also $3\tau C_2\le\eta$. Then $G_{+,1}(A_+)\cap C'=\varnothing$.
Suppose $m\in G_{-,1}(A_-)\cap G_{+,1}(A_+)\cap\overline U_\nu$. Then $m\in W'_+\cup W'_-$,
say $m\in W'_\pm$, and $m=\beta^+\mathfrak s_\psi(y)$ with $y$ in the
$\frac14\delta_\zeta$-neighbourhood of $\mathsf K_\pm$. By \eqref{eq:fp-shift},
$G_{+,1}^{-1}(m)=\beta^+\mathfrak s_\psi(y-(0,0,\tau_\pm,0))\in A_+$, so by
Lemma~\ref{lem:fp-box}\,(b) the model point $y-(0,0,\tau_\pm,0)$ has $b=e=0$, that is,
$y=(s,a,\tau_\pm,0)$ and
\[
 m=\beta^+(s,\theta,r,0),\qquad\sigma_\Gamma\bigl(r-\psi(\theta)\bigr)=\tau_\pm=\mp\tau .
\]
So $m\in N^\mu_+$ with the future box coordinate in\/ $\mathfrak U_\mp$. By
\eqref{eq:fp-allowed}, $m\in N^\mu_-$ with an allowed past box coordinate. Hence
$m\in\mathfrak M^\circ\cap O_\pm$, and by Lemma~\ref{lem:fp-box}\,(d) and
\eqref{eq:fp-invariant}, $\pi_+(\ell_{\beta^-}(m))\in\mathfrak U_\mp$, which contradicts
\eqref{eq:fp-sign}. Therefore
\begin{equation}\label{eq:fp-limit}
 G_{-,1}(A_-)\cap G_{+,1}(A_+)\cap\overline U_\nu=\varnothing .
\end{equation}

\emph{Step 7: smoothing.} By compactness there is $\delta_3>0$ such that there are no points
$y_\pm\in G_{\pm,1}(A_\pm)$ with\/ $|y_--y_+|<\delta_3$ and $\dist(y_-,\overline U_\nu)<
\delta_3$: otherwise a limit of such pairs would be a point of the set in \eqref{eq:fp-limit}.
Lemma~\ref{lem:fp-conj} gives Hamiltonians $H_\pm$ on $[0,1]$ with\/ $\|H_\pm(v,\cdot)\|_\infty
\le\sup|H^{\mathrm m}_\pm|\le\eta$ and with flows within $\min(\frac12\eta,\frac13\delta_3)$ of
$G_{\pm,v}$. Then (a) holds; (b) follows from (3a), \eqref{eq:fp-future-close} and the
closeness of the flows; and if $m=\phi_{-,1}(\sigma_-)=\phi_{+,1}(\sigma_+)\in\overline U_\nu$
with $\sigma_\pm\in A_\pm$, the points $y_\pm=G_{\pm,1}(\sigma_\pm)$ violate the choice of
$\delta_3$. This proves (c).
\end{proof}

No derivative of $\psi$ is used: the barrier enters the construction only through the
straightening $\mathfrak s_\psi$, which is a homeomorphism, and through the description of
the sheets in Lemma~\ref{lem:fp-box}\,(b). The derivatives of the diffeomorphism\/ $\Upsilon$
of Lemma~\ref{lem:fp-area}, which depend on the shape of the allowed arc, enter neither the
bound $7\mathfrak a$ for the Hamiltonian nor the closeness (3a).

\subsection{Proof of Theorem~\ref{thm:fp-transfer}}\label{ss:fp-proof}
Suppose that $(\gamma_P,\gamma_Q)$ is not a transfer pair in\/ $\Reg$, and let $K$, $\Gamma$,
$\mathfrak V$ be given by Theorem~\ref{thm:br-barrier}, as in Section~\ref{ss:fp-setting}.
The circle\/ $\Gamma$ is an essential invariant circle, a Lipschitz graph in the central chart,
with an irrational rotation number. The choices are made in the following order.
\begin{enumerate}[label=\textup{(\arabic*)},leftmargin=*]
\item \emph{The pieces.} If\/ $Z=A_-(\Gamma)\cap A_+(\Gamma)$ is empty, let $\mu=1$ and\/
$\mathsf N=\varnothing$; otherwise let $\mu$, $\mathsf N$, the boxes and the sets $Z_\nu$,
$V_\nu$, $U_\nu$, $O_\nu$, $\mathsf E_\nu$ be given by Proposition~\ref{prop:fp-cover}. Put
$X=X_\mu$ and let $A_\pm\subset X$ be as in Definition~\ref{def:fp-box}; they are nonempty and
compact, and $A_-\cap A_+=\bigcup_\nu Z_\nu\subset\bigcup_\nu V_\nu$.
\item \emph{The constants of Theorem~\ref{thm:tt-rigidity}.} Choose $C^\infty$ functions
$\chi_\nu:X\to[0,1]$ with $\chi_\nu=1$ on $V_\nu$ and support in $U_\nu$. They determine $M$
and $d_*$, with $0<d_*<\infty$. Put $\eta=d_*/(16M)$.
\item \emph{The moves.} For every $\nu\in\mathsf N$ let $H^\nu_\pm$ be the Hamiltonians of
Proposition~\ref{prop:fp-moves} for $\nu$ and $\eta$, with the flows $\phi^\nu_{\pm,v}$. In
their construction the order is: the box data and $\epsilon$, the allowed arc, the model
Hamiltonian of the past side, the sets $C_\pm$, the cut-off functions $\zeta_\pm$, the shift
$\tau$, and finally the smoothing of $\psi$ and of the Hamiltonians.
\item \emph{The tolerance for the tori.} There is $\delta\in(0,2\eta]$ such that for every
$\nu$ and all compact sets $L'_\pm\subset X$ with $\dist(\sigma,A_\pm)\le\delta$ for
$\sigma\in L'_\pm$:
\begin{equation}\label{eq:fp-tolerance}
 \dist\bigl(\phi^\nu_{\pm,v}(\sigma),A_\pm\bigr)\le2\eta\quad(\sigma\in L'_\pm,\ 0\le v\le1),
 \qquad\phi^\nu_{-,1}(L'_-)\cap\phi^\nu_{+,1}(L'_+)\cap\overline U_\nu=\varnothing .
\end{equation}
Indeed, the maps $(v,x)\mapsto\phi^\nu_{\pm,v}(x)$ are uniformly continuous on the compact
set $[0,1]\times\{x:\dist(x,A_\pm)\le1\}$, which gives the first assertion by
Proposition~\ref{prop:fp-moves}\,(b). If the second failed for a sequence
$\delta_i\to0$, there would be points $\sigma^i_\pm$ with\/ $\dist(\sigma^i_\pm,A_\pm)\le
\delta_i$ and $\phi^\nu_{-,1}(\sigma^i_-)=\phi^\nu_{+,1}(\sigma^i_+)\in\overline U_\nu$; for a
subsequence $\sigma^i_\pm\to\sigma_\pm\in A_\pm$, and $\phi^\nu_{-,1}(\sigma_-)=
\phi^\nu_{+,1}(\sigma_+)\in\overline U_\nu$, contrary to Proposition~\ref{prop:fp-moves}\,(c).
The set\/ $\mathsf N$ is finite.
\item \emph{The smooth exact tori.} By Proposition~\ref{prop:fx-smooth} there are $C^\infty$
embedded tori $L^0_\pm\subset T^*\T^2_d$ such that $\tau_\Gamma(L^0_\pm)$ are closed exact
Lagrangian submanifolds and the Hausdorff distance between $L^0_\pm$ and $A_\pm(\Gamma)$ is
so small that, by Lemma~\ref{lem:fx-covering}, the sets $L_\pm=\tau_\Gamma(\mathsf c_\mu^{-1}
(L^0_\pm))$ satisfy $\dist(\sigma,A_\pm)\le\delta$ for $\sigma\in L_\pm$. By
Lemma~\ref{lem:fx-covering} the sets $L_\pm$ are compact embedded tori in $X$, of class
$C^\infty$ since $\mathsf c_\mu$ is a local diffeomorphism, on which $d\lambda$ vanishes and
$\lambda$ has zero periods; so they are closed exact Lagrangian submanifolds of $X$.
\end{enumerate}

If\/ $\mathsf N=\varnothing$, the last assertion of Theorem~\ref{thm:tt-rigidity} with
$r=\delta\le2\eta<d_*$ shows that such $L_\pm$ do not exist, a contradiction. Otherwise
apply Theorem~\ref{thm:tt-rigidity} with $r=2\eta$. By \eqref{eq:fp-tolerance} for
$L'_\pm=L_\pm$, condition \eqref{eq:tt-near} holds; by Proposition~\ref{prop:fp-moves}\,(a),
$h\le2\eta$; and
\[
 r+2Mh\le2\eta+4M\eta\le6M\eta=\tfrac38\,d_*<d_* .
\]
Hence there is $\nu$ with $\phi^\nu_{-,1}(L_-)\cap\phi^\nu_{+,1}(L_+)\cap V_\nu\ne\varnothing$.
Since $V_\nu\subset\overline U_\nu$, this contradicts \eqref{eq:fp-tolerance}. Therefore
$(\gamma_P,\gamma_Q)$ is a transfer pair in\/ $\Reg$. \qed

\begin{remark}[what the proof uses]\label{rem:fp-inputs}
Besides the results of the paper which are quoted, the proof uses the statements
of Theorems~\ref{thm:br-barrier} and~\ref{thm:ft-ring} in the form recalled in
Section~\ref{ss:fp-setting}, the exclusions \ref{M1}--\ref{M4}, \ref{K1}, \ref{K2} and
\ref{M5}, which are hypotheses, and the following external results: the Jordan curve
theorem, the Riemann mapping theorem and the theorems of Carath\'eodory and of Kellogg and
Warschawski on the boundary behaviour of conformal maps, which give the smooth Schoenflies
theorem in the form of Lemma~\ref{lem:fp-disc}; Seeley's extension theorem; the extension
lemma for smooth functions on closed submanifolds \cite[Lemma~5.34]{Lee13}; and the
theorems of Peano and of Arzel\`a and Ascoli in Lemma~\ref{lem:fp-flows}. The order of the limits matters at two places. First,
the moves are constructed for the Lipschitz sheets $A_\pm$, through the straightening of the
height, which is a homeomorphism; the smooth Hamiltonians are obtained afterwards
\textup{(}Lemma~\ref{lem:fp-conj}\textup{)}, and only the absence of common points in the
compact set\/ $\overline U_\nu$, which is stable under uniform approximation, is carried over.
Secondly, the smooth exact tori are chosen after all the moves, so that one pair of tori
serves for all the pieces \textup{(}step (4)\textup{)}; the isotopies which bring them to the
zero section do not enter the estimates of Theorem~\ref{thm:tt-rigidity}.
\end{remark}

\subsection{The orbit along a route with folds}\label{ss:fp-main}
We can now prove Theorem~\ref{thm:fo-main}, that is, condition \ref{C2}. Let the
hypotheses of Theorem~\ref{thm:fo-C1} hold, let $F\in\Sect(O,\bar a)$, $E\in M_F$ and
$\varrho\in\{1,2\}$, and let an admissible system of passages for the route
$\mathfrak r^\varrho$ be given for which the level $\Lambda_{F,E}$ has no violations
\textup{(}Section~\ref{ss:fo-exclusions}\textup{)}.

\begin{proof}[Proof of Theorem~\ref{thm:fo-main}]
Let $p_{f,1},\dots,p_{f,k}$, $k\ge0$, be the fold points of the route, in the order in
which the route passes them. For $k=0$ the statement is Theorem~\ref{thm:dyn-main}. Let
$k\ge1$. By \ref{O7} the neighbourhoods\/ $|J-J_f(E)|\le u_f$ of the folds are pairwise
disjoint, they contain neither nodes nor the points of the first and of the last station,
and the twist is at least $b_0$ on the parts of the continued segments outside the sets\/
$|J-J_f(E)|<\frac12u_f$. For the fold
$p_{f,i}$ let $p^{\mathrm{in}}_i$ and $p^{\mathrm{out}}_i$ be its two cuts, in the order of
the route, with the end stations at these points
\textup{(}Proposition~\ref{prop:fc-ends}\textup{)}, and let $q^{\mathrm{in}}_i$,
$q^{\mathrm{out}}_i$ be the points of its two outer stations
\textup{(}Section~\ref{ss:fo-exclusions}\textup{)}, so that the route passes
$q^{\mathrm{in}}_i$, $p^{\mathrm{in}}_i$, the fold point, $p^{\mathrm{out}}_i$ and
$q^{\mathrm{out}}_i$ in this order. As in the proof of Theorem~\ref{thm:dyn-main} the
first and the last station have points on the first segment in $D_1$ and on the last
segment in $D_2$, and the cycles of their anchors lie in\/ $\T^n\times D_1$, respectively
in\/ $\T^n\times D_2$.

\emph{Between the folds.} Consider the following pairs of stations: the first station and
the outer station at $q^{\mathrm{in}}_1$; the outer stations at $q^{\mathrm{out}}_i$ and at
$q^{\mathrm{in}}_{i+1}$, $1\le i<k$; the outer station at $q^{\mathrm{out}}_k$ and the last
station. The part of the route between the points of such a pair contains no fold point,
and the twist is at least $b_0$ at its points which are not close to the nodes. The
passages and the arrows of the given system which belong to this part form a system which
is admissible for the two stations of the pair in the sense of
Definition~\ref{def:nodes-system} \textup{(}item \textup{(i)} of the definition in
Section~\ref{ss:fo-exclusions}\textup{)}, without violations. By
Theorem~\ref{thm:nodes-chains} every anchor of the first station of the pair is joined to
every anchor of the second one by a chain in $\Reg^\varrho$; by
Lemma~\ref{lem:fo-near}\,(a) the anchors of an outer station are the same in the two
senses.

\emph{Near a fold.} By Lemma~\ref{lem:fo-near}\,(b) every anchor of the outer station at
$q^{\mathrm{in}}_i$ is joined by a chain to every anchor of the end station at
$p^{\mathrm{in}}_i$, and every anchor of the end station at $p^{\mathrm{out}}_i$ to every
anchor of the outer station at $q^{\mathrm{out}}_i$.

\emph{Across a fold.} For every fold $p_{f,i}$ the regular domain satisfies the periodic
exclusions and the fold passage of the system satisfies \ref{M1}--\ref{M4}, \ref{K1}, \ref{K2} and
\ref{M5}. By Proposition~\ref{prop:fx-ends} there are entrance data at the end of the fold
which corresponds to $p^{\mathrm{in}}_i$ and exit data at the other end; let $\gamma_{P,i}$
and $\gamma_{Q,i}$ be their anchors, which are anchors of the end stations at
$p^{\mathrm{in}}_i$ and at $p^{\mathrm{out}}_i$. By Theorem~\ref{thm:fp-transfer} the pair
$(\gamma_{P,i},\gamma_{Q,i})$ is a transfer pair in $\Reg^\varrho$.

Let $\gamma_0$ be an anchor of the first station and $\gamma_\infty$ an anchor of the last
one. The chains from $\gamma_0$ to an anchor of the outer station at $q^{\mathrm{in}}_1$ and
from it to $\gamma_{P,1}$, the pair $(\gamma_{P,1},\gamma_{Q,1})$, the chains from
$\gamma_{Q,1}$ through an anchor of the outer station at $q^{\mathrm{out}}_1$ and an anchor
of the outer station at $q^{\mathrm{in}}_2$ to $\gamma_{P,2}$, and so on up to the chain
from $\gamma_{Q,k}$ to $\gamma_\infty$, form together one finite sequence of hyperbolic cycles
in $\Reg^\varrho$ in which every two consecutive cycles are a transfer pair, that is, a
chain from $\gamma_0$ to $\gamma_\infty$. By Theorem~\ref{thm:dyn-orbit}, applied with
neighbourhoods of points of $\gamma_0$ and of $\gamma_\infty$ which lie in\/
$\T^n\times D_1$ and in\/ $\T^n\times D_2$, there is an orbit in $\Reg^\varrho$ which passes
from the first of these sets to the second.
\end{proof}

\begin{remark}\label{rem:fp-final}
\begin{enumerate}[label=\textup{(\arabic*)},leftmargin=*]
\item \emph{One level.} The orbit lies on the level $\Lambda_{F,E}$ of the given
Hamiltonian $H+F$. The translated tori, their smooth approximations and the Hamiltonian
deformations in the cotangent bundle of the torus appear only in the proof by
contradiction of Theorem~\ref{thm:fp-transfer}; they are not parts of the orbit, and no
auxiliary Hamiltonian or energy is used in its construction.
\item \emph{What is not uniform.} The barrier, the pieces of the intersection, the
covering and the deformations are chosen for a given perturbation and a given energy. The
theorem gives no estimate of the time which the orbit spends near a fold.
\item \emph{The hypotheses.} The passage of a fold uses the periodic exclusions, the
exclusions \ref{M1}--\ref{M4}, \ref{K1}, \ref{K2} for the fold passage and the additional
exclusion \ref{M5}. All of them are hypotheses in this part. Their removal for at least
one of the two routes, outside the zero sets of countably many exclusion charts, is the
subject of Part~VIII.
\end{enumerate}
\end{remark}
}{}

\part{Violations and transversality}\label{part:violations}
\IfFileExists{sections/48-viol-setting.tex}{\section{Violations: the setting and the result}\label{sec:viol-setting}

Parts~VI and~VII prove that the level $\Lambda_{F,E}$ carries an orbit from\/
$\T^n\times D_1$ to\/ $\T^n\times D_2$ along one of the two routes, provided that for this
route there is an admissible system of passages for which the level has no violations.
The violations are failures of the exclusion hypotheses: the periodic exclusions
\ref{Pe1}--\ref{Pe3} for the regular domain of the route, the hypotheses
\ref{M1}--\ref{M4}, \ref{K1}, \ref{K2} for the passages and \ref{K1}, \ref{K2} for the
arrows of the system, and \ref{M5} for the passages of the folds. In this part we prove
condition \ref{C3}: the pairs $(F,E)$ for which both routes have violations for every
admissible system lie in the shadows of countably many exclusion charts. Together with
Theorems~\ref{thm:fo-C1} and~\ref{thm:fo-main} this gives the exclusion property of
Definition~\ref{def:exclusion}.

\subsection{The result}\label{ss:vi-result}
Throughout this part $n\ge3$, $H\in\fH$, $L=(D_1,D_2)\in\cL(H)$, $\sigma>0$, $X=\cA_\sigma$,
and $\mathfrak r^1$, $\mathfrak r^2$, $\Sect(O,\bar a)$, $\cI$ are the routes, the sector
and the interval of energies of Theorems~\ref{thm:prep-three} and~\ref{thm:prep-higher},
chosen with the conditions \ref{O1}--\ref{O11} and with the conditions
\ref{O12}--\ref{O15} stated below. For $F\in\Sect(O,\bar a)$ let $M_F\subset\cI$ be the compact set of
Theorem~\ref{thm:fo-C1}, and let
\[
 \mathbf P=\bigl\{(F,E):\ F\in\Sect(O,\bar a),\ E\in M_F\bigr\}.
\]
For $(F,E)\in\mathbf P$ and $\varrho\in\{1,2\}$ the regular domain
$\Reg^\varrho=\Reg^\varrho_{F,E}$, the systems of passages for the route
$\mathfrak r^\varrho$, the systems which are admissible for the route, that is, for its
first and its last station, and the notion ``the level has no violations
for the system'' are those of Definition~\ref{def:nodes-system} and of
Section~\ref{ss:fo-exclusions}, with the additional requirement \ref{vi-V0}, \ref{vi-V1} on the
sections which is made in Section~\ref{ss:vi-sections}. Admissible systems exist
\textup{(}Theorem~\ref{thm:nodes-chains}, Lemma~\ref{lem:fo-near},
Proposition~\ref{prop:fx-passage}, Lemma~\ref{lem:vi-sections}\textup{)}.

\begin{definition}\label{def:vi-obstructed}
Let $(F,E)\in\mathbf P$. The route $\mathfrak r^\varrho$ is \emph{obstructed} on the level
$\Lambda_{F,E}$ if for every admissible system of passages for $\mathfrak r^\varrho$ the
level has violations.
\end{definition}

\begin{theorem}[exclusion]\label{thm:vi-main}
There is a countable family $(Q_j)_{j\in\N}$ of exclusion charts, in the sense of
Definition~\textup{\ref{def:chart}}, such that every pair $(F,E)\in\mathbf P$ for which both
routes are obstructed on the level $\Lambda_{F,E}$ belongs to $\bigcup_j\cZ(Q_j)$.
\end{theorem}

This is condition \ref{C3}. The theorem is proved in Section~\ref{sec:covering}.

\begin{corollary}\label{cor:vi-exclusion}
For every $F\in\Sect(O,\bar a)$ and every $E\in M_F$,
\[
 (F,E)\in\cT_L(H)\ \cup\ \bigcup_{j\in\N}\cZ(Q_j) .
\]
\end{corollary}

\begin{proof}
If $(F,E)$ does not belong to the shadows, then by the theorem one of the two routes is not
obstructed: there is an admissible system of passages for it for which the level has no
violations. By Theorem~\ref{thm:fo-main}, $(F,E)\in\cT_L$.
\end{proof}

\subsection{The plan}\label{ss:vi-plan}
The proof has three ingredients.

\emph{Elementary configurations.} A violation of an exclusion hypothesis is reduced to the
existence of a \emph{configuration} of one of finitely many types: a finite collection of
points of the level, of tangent lines and of integers which satisfies $m+1$ equations,
where $m$ is the number of the free coordinates of the configuration. The types and the
numbers $m$ are listed in the table; $q$ is the number of the pairs of the chart in which a
passage is considered, $v$ and $v_{\rm f}$ are the numbers of the vertices and of the free
vertices of a graph, and the hypotheses on the
right are those to whose failure the type corresponds.
\begin{center}
\begin{tabular}{llll}
type & configuration & $m$ & hypothesis\\ \hline
P1 & a cycle with a multiplier which is a root of unity & $2n-2$ & \ref{Pe1}\\
P2 & two cycles with commensurable actions & $0$ & \ref{Pe2}\\
P3 & a non-transverse heteroclinic point & $4n-6$ & \ref{Pe3}\\
M1 & a common line of the kernels of the two labels & $4q-2$ & \ref{M1}\\
J & a critical zero of the density of the labels & $2$ & \ref{M2}, \ref{M5}\\
I$_\pm$ & a degenerate loss of immersivity on the singular curve & $2$ & \ref{M3}\\
T$_\pm$ & a tangency of the images of two singular points & $4$ & \ref{M4}\\
E & a finite graph of positions with an excess of edges & $2v_{\rm f}$ & \ref{K1}, \ref{K2}\\
C & a simple cycle of positions with a root of unity & $2v$ & \ref{K1}\\
R & an infinite repetition of a word & $4$ & \ref{K2}
\end{tabular}
\end{center}
The index of the types I$_\pm$ and T$_\pm$ refers to the label, of the past or of the future
side of the passage, which is concerned \textup{(}Section~\ref{sec:sides}\textup{)}.
The reductions are Lemmas~\ref{lem:pv-reduction}, \ref{lem:sl-reduction}
and~\ref{lem:wo-reduction}: if no configuration of these types exists, the hypotheses
hold. A configuration of a later type is considered only where the earlier ones are
absent; for instance, the density of the labels is defined on the surface of the meetings,
which exists where the kernels have no common line.

\emph{Route charts.} Near every configuration the $m+1$ equations are written as a route
chart in the sense of Section~\ref{sec:route-charts}: a regular map of the perturbation,
of $m$ unknowns and of the energy, which involves the perturbation only near the route,
and which has the rank $m+1$ with respect to the unknowns and to finitely many probes.
To define the equations for all the perturbations close to the given one, the coordinate
maps of the charts of Parts~III, VI and~VII are frozen, and only the level function is
recomputed \textup{(}Section~\ref{sec:probes}\textup{)}; the reason is that these
coordinate maps depend on the norm of the perturbation, which is not a differentiable
function. The rank is computed by means of perturbations supported in small boxes, each of
which changes the passage of the orbits through the box by a prescribed Hamiltonian field
and changes nothing else in the equations. The route charts are constructed in
Section~\ref{sec:periodic} for the periodic orbits, in Section~\ref{sec:sides} for the two
sides of a passage and their labels, and in Section~\ref{sec:words-charts} for the words.

\emph{Covering.} The route chart which is constructed near a configuration must vanish at
all the configurations of the same type which are close to it, for the perturbations and
the energies close to the given ones; and countably many charts must suffice. For this
purpose a configuration is recorded together with the invariant sets and the asymptotic
orbits which certify it, in a space with a countable base. A record of a nearby system
which is close to the given one is identified with a configuration of the frozen objects
of the given one by two uniqueness properties: an invariant set which lies in the tube of
a frozen chart lies on its graph, and an orbit which approaches an orbit of the graph fast
enough lies on its strong fibre. Then Proposition~\ref{prop:rc-cover} applies. This is the
content of Section~\ref{sec:covering}. The set\/ $\mathbf P$ is not assumed to be
measurable, and nothing is assumed about the dependence of the invariant circles, of the
minimal sets and of the violations on the pair $(F,E)$.

\subsection{The sections of the passages}\label{ss:vi-sections}
The rank of a route chart for a passage is computed by probes which are placed on the
orbits of the passage near its section and which must not change the twist chart of the
passage. This requires two properties of the sections, which we add to the definition of
the passages and of the arrows of an admissible system.

Every twist chart of Parts~VI and~VII is obtained by Theorem~\ref{thm:hyp}: through
Proposition~\ref{prop:ring-normal} for the edges, the strips and the inner stations of the
free turns, through
Lemma~\ref{lem:fc-normal} for the folds, and through Proposition~\ref{prop:ring-family},
that is, through Proposition~\ref{prop:ring-normal} in the coordinates of
Lemma~\ref{lem:ring-floquet}, for the families; no cycle of a family has a negative real
multiplier, so in these coordinates the angle has the period one, and the map\/ $\Phi$ of
Lemma~\ref{lem:ring-floquet} is injective on $\T\times\mathsf P_0\times\{|\zeta|<3\rho_1\}$
\textup{(}Proposition~\ref{prop:ring-family}, Lemma~\ref{lem:ring-floquet}\,(d)\textup{)}. The theorem is applied to a
Hamiltonian which is modified outside the set where $|\zeta|\le\rho$ and $J$ lies in the
interval\/ $\mathsf P_1'$ of the proof of Proposition~\ref{prop:ring-normal}, where
$\rho\le\rho_1$ is the number of the theorem, and which does not depend on the Hamiltonian
of the chart outside the set where $|\zeta|\le2\rho$ and $J$ lies in the support of the
cut-off function of that proof \textup{(}Figure~\ref{fig:reading-region}\textup{)}. The \emph{reading region} of the twist chart is this set,
the set\/ $\mathcal R\subset\widetilde{\mathcal V}$ of Definition~\ref{def:pb-reading}; the
graph, the fibres and the step of the chart are determined by the Hamiltonian of the chart
on\/ $\mathcal R$. We denote by\/ $\overline{\mathcal R}$ its closure in\/
$\widetilde{\mathcal V}$; since\/ $\mathcal R$ is compact
\textup{(}Definition~\ref{def:pb-reading}\textup{)}, $\overline{\mathcal R}=\mathcal R$. It is
contained in the set\/
$|\zeta|\le2\rho$ of the coordinates of Proposition~\ref{prop:ring-normal}, respectively of
Lemma~\ref{lem:fc-normal}, and for a family in the image of this set under the map\/
$\Phi\times\id$ of Proposition~\ref{prop:ring-family}. For a twist chart on a restricted
chart\/ $\widetilde{\mathcal V}$ is the domain of the restricted chart, and\/ $\mathcal R$ is
the image\/ $\Theta(\mathsf R_2)$ of the reading region of the second datum
\textup{(}Proposition~\ref{prop:pb-nested}\textup{)}.

All the reduced charts which carry the passages and the arrows are injective: an edge
chart, on the torus of its angles, is the composition of a clock chart, of the solution of
the equation of the level with respect to the momentum of the clock, of the affine change
\eqref{eq:edge-variables} of the actions and of a shift of the momenta which depends on
the angles and on the time \textup{(}Proposition~\ref{prop:edge-field}\textup{)}; the model
charts are injective by definition \textup{(}Section~\ref{sec:dyn-models}\textup{)}; the fold
chart is considered on the torus of the angles, where it is injective by
Lemma~\ref{lem:fc-torus}\,(b); and for a restricted chart the map\/ $\Xi_1\circ\imath_1$
is an injective immersion \textup{(}Section~\ref{ss:ring-restricted}; the first chart is
injective by the choice of its number $\rho_1$ in \ref{O12},
Remark~\ref{rem:pb-times}\,(3), (4)\textup{)}. We write\/
$\Xi$ for the chart map in all these cases. The requirements are:
\begin{enumerate}[label=\textup{(V\arabic*)},leftmargin=*,start=0]
\item\label{vi-V0} \emph{Separation.} The section\/ $\mathcal S$ of the passage does not meet
the closure\/ $\overline{\mathcal R}$ of the reading region of its twist chart. For an arrow,
the closure of the surface\/ $\fM$ meets the closure of the
reading region of neither of the two twist charts.
\item\label{vi-V1} \emph{Single crossing.} For every point $w$ of the traces\/ $\mathcal W^-$,
$\mathcal W^+$ of the passage, with the time $s_w$, the solution of the system of the chart
through $w$ is defined for\/ $|s-s_w|\le\tau_{\max}$, in the lifted time, it meets the
lifted section on this interval only at $w$, and the corresponding arc in\/
$\widetilde{\mathcal V}$ is injective. For an arrow there is a number $\tau_{\max}>0$ such
that for every point $w$ of\/ $\fM$ the solution through $w$ is defined for\/
$|s|\le\tau_{\max}$, lies at the time $-\tau_{\max}$ on a strong unstable fibre of the first
chart and at the time $\tau_{\max}$ on a strong stable fibre of the second one, with the
fibre coordinates less than $r_f/C_f$, and the corresponding arc in\/
$\widetilde{\mathcal V}$ is injective.
\end{enumerate}
The map\/ $\Xi$ is injective and continuous \textup{(}for a reduced chart it is a local
diffeomorphism, for a restricted chart an immersion\textup{)}, and the set\/
$\overline{\mathcal R}=\mathcal R$ is compact: in the lifted coordinates of the datum it is
compact modulo the lattice\/ $\Gamma$ of the translations of the angles, which the chart
identifies \textup{(}Definition~\ref{def:pb-datum}, \textup{(D1)}, \textup{(D3))}. Hence\/
$\Xi(\overline{\mathcal R})$ is compact, and a point of the image of\/ $\Xi$ which is a limit
of points of\/ $\Xi(\mathcal R)$ belongs to\/ $\Xi(\overline{\mathcal R})$. Thus under
\ref{vi-V0} the image of
the section does not meet the closure of\/ $\Xi(\mathcal R)$ in the level, and every point
of the image of the section has a neighbourhood which does not meet\/ $\Xi(\mathcal R)$. Under
\ref{vi-V1} the image of the arc is an embedded arc of an orbit in $\Reg$, which meets the
image of the section at one point. We recall that
the strong fibres of a twist chart lie in the set where\/ $|\zeta|<\rho$ and $J$ belongs to
the interval\/ $\mathsf P_1'$ of the proof of Proposition~\ref{prop:ring-normal}, hence in
the reading region.

\begin{lemma}[separation]\label{lem:vi-separation}
Let \ref{vi-V0} and \ref{vi-V1} hold.
\begin{enumerate}[label=\textup{(\alph*)},leftmargin=*]
\item Let $w$ be a point of the lifted meeting set of a passage whose two labels lie in the
ring. Then the solution of the system of the chart through $w$ is defined for all times, it
is injective as a curve in\/ $\widetilde{\mathcal V}$, and it meets the lifted section only
at $w$. If $w'$ is another such point and $w'$ is not the image of $w$ under a power of\/
$T_d$, in particular if $w'\ne w$ and the times of $w$ and $w'$ differ by less than $d$,
then the images under\/ $\Xi$ of the solutions through $w$ and $w'$ are disjoint.
\item For an arrow, every point of\/ $\fM$ whose two labels lie in the rings has a
neighbourhood $N$ in\/ $\fM$ such that for any two different points of $N$ whose labels lie
in the rings the images under\/ $\Xi$ of the solutions through them are disjoint.
\end{enumerate}
\end{lemma}

\begin{proof}
(a) Let $\tau_-,\tau_+\in(0,\tau_{\max}]$ be the numbers of \ref{ps-b1} for $w$ on the two
traces, and $s_w$ the time of $w$. The labels lie in the ring, which is invariant under the
step; so the solutions of the restricted system through the bases of $w$ are defined for
all times, and by \ref{T4r} the solution through $w$ is defined for all times and lies on
strong unstable fibres for $s\le s_w-\tau_-$ and on strong stable fibres for
$s\ge s_w+\tau_+$. These parts of the solution lie in the reading region\/ $\mathcal R$,
which the section does not meet by \ref{vi-V0}; and for\/ $|s-s_w|\le\tau_{\max}$ the solution
meets the lifted section only at $w$, by \ref{vi-V1}. If the solution were not injective in\/
$\widetilde{\mathcal V}$, it would be periodic, and it would pass through the point $w$,
which does not belong to\/ $\mathcal R$, at arbitrarily large negative times. Let $w'$ be as
in the statement, and suppose that the images of the solutions $\tilde z$, $\tilde z'$
through $w$, $w'$ have a common point. Since\/ $\Xi$ is injective, there are times $t$, $t'$
with $t'-t=kd$, $k\in\Z$, and $\tilde z'(t')=T_d^k\tilde z(t)$; the system commutes with
$T_d$, so $\tilde z'(s+kd)=T_d^k\tilde z(s)$ for all $s$. Then $T_d^kw$ is a point of the
lifted section on the solution through $w'$, hence $T_d^kw=w'$, contrary to the
assumption. If the times differ by less than $d$, then $k=0$ and $w'=w$.

(b) Let $w\in\fM$ be such a point and $\tilde z$ the solution through it, with
$\tilde z(0)=w$. As in (a), by \ref{vi-V1} and \ref{T4r} it is defined for all times and lies
in the reading region of the first chart for $s\le-\tau_{\max}$ and in that of the second
one for $s\ge\tau_{\max}$, and it is injective. For $j\in\Z$ let $P_j$ be the map which
sends a point $w_1$ of the slice $s=0$ to the translate by $-jd$ in the time of the point
of the solution through $w_1$ at the time $jd$; it is continuous where it is defined. For
$|j|d\ge\tau_{\max}$ the point of the solution at the time $jd$ lies in the reading region of
one of the two charts, and so does $P_j(w)$, because the reading regions are invariant
under the translations of the time by $d$; by \ref{vi-V0} these points do not lie in the
closure of\/ $\fM$. The finitely many points $P_j(w)$ with $0<|j|d<\tau_{\max}$ are
different from $w$. Hence $w$ has a neighbourhood $N$ in\/ $\fM$ such that $N$ does not meet
$P_j(N)$ for $0<|j|d<\tau_{\max}$. Let $w_1\ne w_2$ be points of $N$ with labels in the
rings whose solutions have images with a common point. As in (a), $w_2=P_k(w_1)$ for some
$k\in\Z$, $k\ne0$; since $w_2$ lies in\/ $\fM$, we
have\/ $|k|d<\tau_{\max}$ by the first part of the argument, applied to $w_1$. This
contradicts the choice of $N$.
\end{proof}

For an arrow we call an open set\/ $\mathcal D'\subset\mathcal D$ \emph{small} if the images
under\/ $\Xi$ of the solutions through any two different points of\/
$\pi_-^{-1}(\mathcal D')$ with labels in the rings are disjoint. By the lemma every point
of\/ $\mathcal D$ whose labels lie in the rings has a small neighbourhood, and the local
form of \ref{K1}, \ref{K2} for the arrow \textup{(}Section~\ref{ss:models-arrow}\textup{)}
may be tested on the small sets: if every point of\/ $\mathcal D$ has small neighbourhoods
for whose branches \ref{K1}, \ref{K2} hold, then the arrow satisfies \ref{K1}, \ref{K2}.

The following elementary fact is used for \ref{vi-V1}.

\begin{lemma}[flow boxes]\label{lem:vi-box}
Let $X_0$ be a vector field of class $C^1$ on a manifold $M$ with a Riemannian metric, let
$c:[-T,T]\to M$ be an injective solution of $\dot z=X_0(z)$, and let $S_0$ be a hypersurface
of class $C^1$ through $c(0)$ which is transversal to $X_0$. There are a neighbourhood $O$
of the arc, a neighbourhood $O_0$ of $c(0)$ and a number $\epsilon>0$ such that every curve
$z:[a,b]\to O$ of class $C^1$ with\/ $|\dot z(t)-X_0(z(t))|\le\epsilon$ for all $t$ is
injective and meets $S_0\cap O_0$ at most once. If $X_0$, $c$ and $S_0$ depend continuously
on a parameter which ranges in a compact set, the field in the topology of $C^1$, then
$\epsilon$ can be chosen independent of the parameter, and $O$, $O_0$ can be chosen as the
neighbourhoods of a radius independent of the parameter.
\end{lemma}

\begin{proof}
The arc is not a point, so $X_0\ne0$ on it, and the solution extends to an interval
$[-T-\delta,T+\delta]$ on which it is still injective: otherwise the solution would be
periodic with periods $p_k$ which tend to a number $p\le2T$, positive because $X_0\ne0$,
and $c(-T)=c(-T+p)$ with $-T+p\le T$. Let $D$ be a small disc of codimension one through
$y_0=c(-T-\delta)$, transversal to $X_0$, and let\/ $\Theta(t,y)$ be the value at the time
$t+T+\delta$ of the solution which starts at $y\in D$. The map\/ $\Theta$ is of class $C^1$,
a local diffeomorphism at the points $(t,y_0)$, and injective on the compact set
$[-T-\delta,T+\delta]\times\{y_0\}$; hence it is a diffeomorphism of a neighbourhood of this
set onto its image. This neighbourhood contains a set $[-T-\delta',T+\delta']\times D'$ with
$0<\delta'<\delta$ and a closed disc $D'\subset D$ around $y_0$, a neighbourhood of
$[-T,T]\times\{y_0\}$, and we take as $O$ the interior of its image. In the coordinates
$(t,y)$ on $O$ we have $X_0=\partial_t$. Let $C$ be a
bound for the norm of the differential of\/ $\Theta^{-1}$ on $O$. For a curve as in the
statement, with the coordinates $(\tau(t),y(t))$,
\[
 |\dot\tau-1|\le C\epsilon,\qquad|\dot y|\le C\epsilon .
\]
If $C\epsilon\le\frac12$, then $\tau$ increases along the curve, so the curve is injective.
Near $c(0)$ the hypersurface $S_0$ is a graph $\tau=\varsigma(y)$ over a ball of the disc,
with a Lipschitz constant $C_\varsigma$, because it is transversal to $\partial_t$; let
$O_0$ be the corresponding neighbourhood. If the curve meets $S_0\cap O_0$ at two times
$t_1<t_2$, then
\[
 \tfrac12(t_2-t_1)\le\tau(t_2)-\tau(t_1)=\varsigma(y(t_2))-\varsigma(y(t_1))
 \le C_\varsigma\,C\epsilon\,(t_2-t_1),
\]
which is impossible if $C_\varsigma C\epsilon<\frac12$. In the case of a compact family
the map\/ $\Theta$ depends continuously on the parameter in the topology of $C^1$, so the
sizes of the neighbourhoods on which it is a diffeomorphism and the constants $C$,
$C_\varsigma$ are bounded uniformly, by compactness.
\end{proof}

The passages of the edges, of the strips, of the inner stations of the free turns with
$n\ge4$ and of the folds are passages for a product
system, constructed in Proposition~\ref{prop:edges-passage} and, for the folds, in
Proposition~\ref{prop:fx-passage}; the inner stations have one strong pair, and their charts
and passages are defined as for the edges \textup{(}Section~\ref{ss:nodes-turn}\textup{)}. In all these cases the map\/ $\varpi$ of
Proposition~\ref{prop:edges-passage} is the projection of the lifted strong angles to
their torus, combined with a shift of the weak angle: there is a lattice\/
$\mathfrak L=\Z^{l'}$ of the space of the positions of $\zeta$ such that $N$ is invariant
under the translations of the positions by the vectors of\/ $\mathfrak L$, and
\begin{equation}\label{eq:vi-periods}
 \varpi(Y,J,\zeta)=\varpi(Y',J',\zeta')\quad\Longrightarrow\quad J'=J,\qquad
 \zeta'-\zeta\in\mathfrak L\times\{0\} .
\end{equation}
This is stated in Section~\ref{ss:edges-chart} for the edges, and holds in the same way,
with $\mathfrak L=\Z$, for the inner stations, in
Section~\ref{ss:nodes-saddle} for the two kinds of strips, and in
Lemma~\ref{lem:fc-torus}\,(a) for the folds. The points of\/ $\mathfrak L\times\{0\}$ are
equilibria of $N$. The section of such a passage is placed at a point $\zeta^\times$ of the
loop \textup{(}Figure~\ref{fig:loop-section}\textup{)}; for a fold, $\zeta^\times$ is the point of a loop of the strong system of the design
part through which the section passes \textup{(}condition \ref{O12},
Proposition~\ref{prop:fx-passage}\textup{)}, and the loops of the fold chart cross the section
near it.

\input{figures/fig-loop-section}

\begin{lemma}\label{lem:vi-sections}
Suppose that the numbers $\rho_1$ of the twist charts satisfy the condition \ref{O12} of
Section~\textup{\ref{ss:vi-order}}. Then the passages of
Corollary~\textup{\ref{cor:edges-passage}}, including the analogous passages of the inner
stations of the free turns with $n\ge4$ \textup{(}Section~\textup{\ref{ss:nodes-turn}}\textup{)}, of
Propositions~\textup{\ref{prop:models-passage}}, \textup{\ref{prop:models-strip}}
and~\textup{\ref{prop:fx-passage}} and the arrows of
Section~\textup{\ref{ss:models-arrow}} can be constructed so that \ref{vi-V0} and \ref{vi-V1}
hold. For this it suffices to take the points $x^\times$ of the proof of
Proposition~\textup{\ref{prop:models-passage}}, and the points of the connections near which
the surfaces of the arrows are constructed, outside the sets\/ $\mathcal R_\Phi$ defined in
the proof below, and to decrease the radii $r_0$ of the sections, the intervals\/
$\mathsf I_\circ$ of Proposition~\textup{\ref{prop:models-passage}}, the rectangles of the
arrows and the thresholds for the errors of the charts, depending on the same data as
before. For a fold passage the decreased radius $r_0$ enters also the conditions of
Proposition~\textup{\ref{prop:fx-passage}} on the half-width $H$ of the fold strip and on the
length of the interval\/ $\cI$, which are taken with it.
\end{lemma}

\begin{proof}
\emph{Product systems.} By \ref{O12}, $2\rho_1$ is less than the distance from
$\zeta^\times$ to\/ $\mathfrak L\times\{0\}$. The section is the image under\/
$\varpi\times\id$ of a set of points $(Y,J,\zeta,s)$ with $\zeta$ in a neighbourhood
$B^\times$ of $\zeta^\times$, which we take so small that the distance from its points
to\/ $\mathfrak L\times\{0\}$ is greater than $2\rho_1$. The set\/
$\overline{\mathcal R}$ lies in the
set\/ $|\zeta|\le2\rho\le2\rho_1$ of the chart, on which\/ $\varpi$ is the identity. If a
point of the section belonged to it, then by \eqref{eq:vi-periods} a point of $B^\times$
would differ from a point of the ball\/ $|\zeta|\le2\rho_1$ by a vector of\/
$\mathfrak L\times\{0\}$, which is excluded. This is \ref{vi-V0}.

The loop $\zeta_0$ is injective modulo\/ $\mathfrak L$: if
$\zeta_0(t')=\zeta_0(t)+(\mathsf m,0)$ with\/ $\mathsf m\in\mathfrak L$ and $t'\ne t$, then
the solutions $\zeta_0(\cdot+t'-t)$ and $\zeta_0+(\mathsf m,0)$ of the system of $N$
coincide; as the time tends to $-\infty$ the first tends to $0$ and the second to
$(\mathsf m,0)$, so\/ $\mathsf m=0$ and the loop is periodic, which it is not. Let
$\tau_{\max}$ be the number of the passage and $T=\tau_{\max}+1$. We apply
Lemma~\ref{lem:vi-box} to the field of $N$ on the quotient by\/ $\mathfrak L$ of a
neighbourhood of the loop, to the arc $\zeta_0|_{[-T,T]}$ and to the hypersurface
$\psi_1=\psi_1(\zeta^\times)$ of the section, which is transversal to the field at
$\zeta^\times=\zeta_0(0)$ (for a fold, to the field of the strong system of the design part
and to its loop through $\zeta^\times$); let $O$, $O_0$, $\epsilon$ be as in the lemma, and let
$B^\times\subset O_0$. The number $\tau_{\max}$ is determined by the loop and by the size of
the fibres of the chart; it does not increase when the radius $r_0$ of the section
decreases. By \eqref{eq:vi-periods} the class of $\zeta$ modulo\/ $\mathfrak L$
is a function on the image of\/ $\varpi$, and along a solution of the system of the chart
in this image it satisfies the equation of $N$ up to the derivatives of $G$, which are at
most $\xi_1$. The points of the traces have\/ $|z|\le r_0$, and for $G=0$ their components
$\zeta$ lie on the manifolds\/ $\mathfrak u$, $\mathfrak s$ of the proof of
Proposition~\ref{prop:edges-passage}, within $Cr_0$ of $\zeta^\times$; for small $G$ the
traces are close to these. Hence, if $r_0$ and $\xi_1$ are small, the solution through a
point $w$ of the traces is defined for\/ $|s-s_w|\le\tau_{\max}$, its component $\zeta$
stays in $O$ modulo\/ $\mathfrak L$ and satisfies the hypothesis of Lemma~\ref{lem:vi-box}.
By the lemma this component is injective modulo\/ $\mathfrak L$, so the arc is injective
in\/ $\widetilde{\mathcal V}$, and it takes a value in $B^\times$ with
$\psi_1=\psi_1(\zeta^\times)$ at most once, so the solution meets the lifted section only
at $w$. This is \ref{vi-V1}. The loops of the edges, of the strips and of the inner stations
form finitely many families which depend continuously on a point of a compact set: the
points of the arcs and the energies, and in addition the matrices $G$ with\/
$\|G-\diag(s)\|\le\tau_0$ for the strips along the old walls, and the corrections of the
closure of the class\/ $\mathcal K_a$ of the step \ref{IV4} for the inner stations
\textup{(}condition \ref{O12}\textup{)};
for a fold the strong systems of the design part and their loops depend continuously on the
parameters $(J,E)$, which range in a compact set, the section being the same for all of
them. We use the parametric form of Lemma~\ref{lem:vi-box}; so the numbers obtained are
uniform in the same sense as the thresholds which they decrease. For a fold the parameter
$J$ changes along a solution, over the time $2\tau_{\max}+2$, by at most $C\xi_1$, and the
systems $N(\cdot\,;J,E)$ of the fold chart differ from those of the design part by terms
which are small in $C^2$ with $\xi_{\mathrm c}$ and $d$
\textup{(}Section~\ref{sec:fold-section}\textup{)}; so the component $\zeta$ of the solution
satisfies the equation of the design system at $(J_0,E)$, with a fixed $J_0$, up to an
error of the order $\xi_1+\xi_{\mathrm c}+d$, its points on the traces lie within
$C(r_0+H+|\cI|+\xi_{\mathrm c}+d+\xi_1)$ of $\zeta^\times$, and the argument applies if these
quantities are small.

\emph{Families.} Let\/ $\Phi$, $\rho_1$ be the map and the number of
Lemma~\ref{lem:ring-floquet} for the twist chart, and\/ $\mathcal R_\Phi$ the closure of the
image under\/ $\Phi$ of the set\/ $|\zeta|\le2\rho_1$; then\/
$\overline{\mathcal R}\subset\mathcal R_\Phi\times(\R/d\Z)$. By \ref{O12} no orbit of the model other
than the cycles of the family lies in\/ $\mathcal R_\Phi$. Hence the homoclinic orbit of
$\gamma(\mathcal E_0)$ has a point outside this closed set, and the times of such points
form an open set. The velocity of an angle along the orbit is an analytic function of the
time which is not identically zero; so we can take the point $x^\times$ of the proof of
Proposition~\ref{prop:models-passage} outside\/ $\mathcal R_\Phi$, and the section in a
neighbourhood of $x^\times$ which does not meet\/ $\mathcal R_\Phi$. This is \ref{vi-V0}. The
homoclinic orbit is injective, because it is not periodic. We apply
Lemma~\ref{lem:vi-box} to the field of $K_*$, to the arc of the orbit with\/
$|t|\le\tau_{\max}+1$ around $x^\times$ and to the hypersurface $x_1=x_1(x^\times)$. The
system of the chart differs from that of $K_*$ by at most $C\xi$, and the points of the
traces lie within $C(r_0+|\mathsf I_\circ|+\xi)$ of $x^\times$; so \ref{vi-V1} follows as
above, if these three quantities are small.

\emph{Arrows.} Let\/ $\mathcal R_{\Phi,1}$, $\mathcal R_{\Phi,2}$ be the sets of the
preceding step for the two twist charts. The connection from $\gamma_1(\mathcal E_0)$ to
$\gamma_2(\mathcal E_0)$ is not contained in their union: if the two cycles coincide, the
connection is an orbit of the model which is not a cycle of the two families, and by
\ref{O12} no such orbit lies in the union; if not, then by \ref{O12} the intersections of the two
sets with the level $\mathcal E_0$ of the model are disjoint closed sets, the connection is
a connected subset of this level, and it meets both of them. We take the point of the
connection near which the surface\/ $\fM$ is constructed outside the two sets, and the
rectangle of the arrow and the error so small that the closure of\/ $\fM$ lies in a
neighbourhood of this point which does not meet them. This is \ref{vi-V0}. The connection is
injective. As the time tends to $-\infty$, respectively to $+\infty$, it approaches a cycle
of the first, respectively of the second family along the strong unstable, respectively
stable manifold of one of its points, which for the model are the fibres of the two charts
\textup{(}Proposition~\ref{prop:ring-family}(b)\textup{)}, and its fibre coordinates decay
exponentially. Hence there is $\tau_{\max}>0$ such that at the times $\mp\tau_{\max}$ the
connection lies on these fibres with the fibre coordinates less than $r_f/(2C_f)$. For a
small rectangle and a small error the solutions through the points of\/ $\fM$ lie at these
times on the fibres of the two charts with the fibre coordinates less than $r_f/C_f$,
because the points of\/ $\fM$ lie on the transported sides, which are close in $C^1$ to those
of the model; and \ref{vi-V1} follows from Lemma~\ref{lem:vi-box} as above.
\end{proof}

From now on a system of passages is called \emph{admissible} if it is admissible in the
sense of Definition~\ref{def:nodes-system} and of Section~\ref{ss:fo-exclusions} and all its
passages and arrows have the properties \ref{vi-V0}, \ref{vi-V1}. By the lemma such systems
exist, and Theorem~\ref{thm:fo-main} applies to them.

\subsection{The order of the choices}\label{ss:vi-order}
Four conditions are added to the lists of Sections~\ref{ss:dyn-order}
and~\ref{ss:fo-order}. Like the previous ones, they have the admissible form.
\begin{enumerate}[label=\textup{(O\arabic*)},leftmargin=*,start=12]
\item\label{O12} \emph{The radii of the twist charts.} The numbers $\rho_1$ with which
Theorem~\ref{thm:hyp} is applied in the construction of the twist charts and of the first
graphs of the restricted charts are chosen as follows. In Theorem~\ref{thm:hyp} the number
$\rho_1$ is only the size of the domain of the Hamiltonian: the radius $\rho\le\rho_1$ of the
cut-off is chosen in the proof, and in \ref{P2} only the bound $C_0$ for the derivatives
refers to the ball\/ $|\zeta|<3\rho_1$, the other conditions being imposed at $\zeta=0$. So
$\rho_1$ need not be small with respect to the strong system, but the constants and the
thresholds of the statements which construct the charts depend on it. Three requirements
are made.
\begin{enumerate}[label=\textup{(\roman*)},leftmargin=*]
\item \emph{Embedding.} If a chart is defined on a lift of some angles, then
$6\rho_1\le1$: two points of the ball\/ $|\zeta|<3\rho_1$ whose angle components differ by a
nonzero integer vector would be at a distance at least one, so the ball embeds in the torus
of these angles. For the twist charts on lifted strong angles, those of the edges, of the
strips and of the inner stations, this is the requirement that the map\/ $\varpi$ be the
identity, respectively be injective, on the set\/ $|\zeta|<3\rho_1$
\textup{(}Sections~\ref{ss:edges-chart}, \ref{ss:edges-passage} and~\ref{ss:nodes-strip}\textup{)}.
The first charts of the restricted charts are defined on a lift of the common angles of a
free turn \textup{(}Proposition~\ref{prop:turn-first}\textup{)}, respectively of the angle
$x_1$ at an old wall \textup{(}Proposition~\ref{prop:senior}\textup{)}; there the
requirement makes the first frames injective \textup{(}Remark~\ref{rem:pb-times}\,(3),
(4)\textup{)}, and accordingly $\rho_1=\frac16$ in Proposition~\ref{prop:turn-graph} and
$\rho_1\le\frac16$ when Proposition~\ref{prop:senior} is applied to the strips along the old
walls. The fold charts are used on the lifted space of Lemma~\ref{lem:fc-average}, on which
the chart map is injective where $|x|<\frac12$; this set contains the tube, since
$\rho\le\rho_1\le\frac13$, and the requirement is not needed for them.
\item \emph{Sections.} For an edge, a strip, an inner station and a fold, $2\rho_1$ is less
than the distance from the point $\zeta^\times$ at which the section of the passage is
placed to the lattice\/ $\mathfrak L\times\{0\}$ of the translates of the saddle
\textup{(}Lemma~\ref{lem:vi-sections}\textup{)}.
\item \emph{Families.} For a family of cycles of a model, the number $\rho_1$ of
Lemma~\ref{lem:ring-floquet} is so small that no orbit of the model other than the cycles of
the family lies in the closure of the image under\/ $\Phi$ of the set\/ $|\zeta|\le2\rho_1$,
that the same holds for the union of these closures for two families which are joined by a
connection \textup{(}two windows of one family included\textup{)}, and that for two
families which are joined by a connection at a level $\mathcal E_0$ on which their cycles
are different, the intersections of these closures with the level $\mathcal E_0$ are
disjoint.
\end{enumerate}
These requirements are met as follows. The strong system of an edge for $n=3$, of a strip
\textup{(}along the old saddle of a node for $n=3$, of a free turn and of an old wall for
$n\ge4$\textup{)} and of an inner station of a free turn is a pendulum, or a product of
pendulums, on lifted angles, and each of its loops joins the saddle to its translate by
$\pm1$ in one angle coordinate. So the loop passes through the point at which this
coordinate is at the distance one half from that of the saddle; the distance of this point
from\/ $\mathfrak L\times\{0\}$ is at least one half, the velocity of this coordinate does
not vanish there, and we place the section there. For the strips along the old walls this
holds for all the matrices $G$ of the wall model with\/ $\|G-\diag(s)\|\le\tau_0$, by
Lemma~\ref{lem:loop-persist}, and for the inner stations for all the corrections of the
class\/ $\mathcal K_a$ of the step \ref{IV4}, since their strong potentials keep a unique
nondegenerate maximum \textup{(}Remark~\ref{rem:higher-class}\textup{)}. For all these charts we take $\rho_1=\frac17$: then $2\rho_1<\frac12$
and $6\rho_1<1$, whatever the strengths, the matrices $G$ and the corrections are. For an
edge with $n\ge4$ the loops of the loop families need not wind
\textup{(}Section~\ref{ss:ep-short}\textup{)}; the loops and the points $\zeta^\times$, which
are chosen continuously on each loop family, are known after the design part, and
$\rho_1\le\frac17$ is so small that \textup{(ii)} holds; the loops form finitely many
families which depend continuously on a point of a compact set, so the bound is uniform.
For a fold the section passes through a point $\zeta^\times$ of a loop of the strong system
of the design part \textup{(}Proposition~\ref{prop:fx-passage}\textup{)}, and the number
$\rho_1\le\frac13$ of Proposition~\ref{prop:fc-chart}, which is determined by the design
data, is taken so small that \textup{(ii)} holds; since \textup{(ii)} is a strict
inequality, it holds also at the points near $\zeta^\times$ at which the loops of the fold
chart cross the section, if $\xi_{\mathrm c}$ and $d$ are small. For the families the
numbers $\rho_1$ exist, because the cycles are hyperbolic in their levels: in the
coordinates of Lemma~\ref{lem:ring-floquet} the system of the model is
$\dot\zeta=B(J)\zeta+O(|\zeta|^2)$ with hyperbolic matrices $B(J)$, so there are a quadratic
form $q$ of $\zeta$ and a constant $c>0$ such that the derivative of $q$ along the solutions
is at least $c\,|\zeta|^2\ge c'|q|$ on the set\/ $|\zeta|\le2\rho_1$, if $\rho_1$ is small; a
solution which stays in this set for all times has a bounded $q$, hence $q=0$ and $\zeta=0$
on it; and on a level the points of this set lie within $C\rho_1$ of the cycle of the
level. For the union of two such sets: two families of cycles which are hyperbolic in their
levels and have a common cycle coincide on all their common levels, because such a cycle
has a unique continuation to the neighbouring levels; so on the common levels the cycles of
two families are either all the same or all different. In the second case the two sets are
disjoint on these levels for small $\rho_1$, the distance between the cycles being bounded
from below on the compact set of these levels, and an orbit, being connected and contained
in one level, lies in one of them. In the first case both sets lie, on a common level,
within $C\rho_1$ of the common cycle. The argument above, applied with the coordinates of
Lemma~\ref{lem:ring-floquet} at finitely many levels, whose images contain, by compactness,
the $r$-neighbourhoods of the cycles for some $r>0$, shows that on every level of the
compact range of the two families the only orbit of the model which stays within the
distance $r$ of the cycle of this level is the cycle itself; so $C\rho_1<r$ suffices.

All the constants and thresholds of Parts~VI and~VII which depend on the numbers $\rho_1$
are those which correspond to these values, and the numbers $\rho_1$ depend only on the
objects on which these constants were allowed to depend. The constants $C_f$, $r_f$ of a
twist chart \textup{(}condition \ref{O13}\textup{)} and the thresholds of its rings and of its
passages \textup{(}Propositions~\ref{prop:edges-chart}, \ref{prop:edges-passage},
\ref{prop:models-passage}, \ref{prop:models-strip}, Corollary~\ref{cor:edges-passage},
Lemmas~\ref{lem:models-tube} and~\ref{lem:vi-sections}\textup{)} depend on $\rho_1$, on the
strong system with its loops, respectively on the model with the family, and on the data of
Proposition~\ref{prop:ring-normal}. They are fixed as soon as these objects are known, as
follows.
\begin{itemize}[leftmargin=*]
\item For $n=3$ the numbers of the edges of a row are fixed right after the strength of
this row, before the strengths of the junior rows, for the compact family of the strong
systems of the arcs of this row; the strengths are at most one, so the loops of all these
pendulums lie in a bounded set which is known after the step \ref{III3}, and the width of
the edge charts is fixed at that stage \textup{(}condition \ref{O2}\textup{)}. The numbers of the strip along the
old saddle of a node are fixed together with those of its senior row, whose strong system
it has.
\item For the strips along the old walls with $n\ge4$: in the step \ref{II4} right after
the signs $s$, uniformly for the matrices $G$ with\/ $\|G-\diag(s)\|\le\tau_0(l,s)$
\textup{(}Section~\ref{ss:nodes-saddle}\textup{)}, before the weight $\kappa_w$ and the
tolerance $\tau$, which they bound \textup{(}condition \ref{O5}\textup{)}.
\item For the strip of a free turn with $n\ge4$: in the step \ref{IV4}, from the data
$\mathsf A$, $b$, $\mathsf D$, $\mathsf V$, $N$ of the model of two active angles
\textup{(}Section~\ref{ss:nodes-saddle}\textup{)}, before the strength $\eta_a$, which they
bound \textup{(}condition \ref{O3}\textup{)}.
\item For the inner stations of a free turn with $n\ge4$: in the step \ref{IV4} right after
$\eta_a$, before the number $M_0^{\mathrm{in}}$ of the inner stations and the cut, which they
bound \textup{(}conditions \ref{O2}, \ref{O4}\textup{)}. Their strong potentials contain the
resonant parts of the correction $\Psi_a$, which is chosen later in this step; so the
numbers are taken uniform on the class\/ $\mathcal K_a$ of the corrections admitted there.
This is possible by Remark~\ref{rem:higher-class}: the closure of\/ $\mathcal K_a$ in
$C^{k_0-1}$ is compact, and for each of its elements the strong potentials of the inner
stations have a unique nondegenerate maximum. Hence the strong systems of the inner
stations, over the points of the two edges, the energies and this closure, form a compact
family with uniformly hyperbolic saddles and continuously varying loops, and the
thresholds, being locally uniform, are uniform on it by a finite covering.
\item For the other edges and for the folds: after the design part. For the families of
cycles of the corrected model of a free turn with $n\ge4$: in the step \ref{IV4}, after the
correction and before $\varkappa_a$; for the families of the other nodes: after the
corrections of their models.
\end{itemize}
\item\label{O13} \emph{Margins.} Every inequality of the conditions \ref{O2}--\ref{O11}
which bounds an error of a chart by a threshold is required with one half of the
threshold. In particular, for every twist chart and every fold chart of Parts~VI and~VII
the error $\epsilon_2$ is strictly less than the number $\xi_0$ of
Proposition~\ref{prop:ring-normal}, of Proposition~\ref{prop:ring-family} or of
Lemma~\ref{lem:fc-normal} by which the chart is obtained; thus the hypotheses of these
statements continue to hold when the Hamiltonian of the chart is changed by a function
which is small in the norm in question. For the first eliminations of the restricted
charts the bounds $\varkappa\le\varkappa_0$ of Proposition~\ref{prop:turn-graph} and
$\eta+\xi\le\xi_0$ of Proposition~\ref{prop:senior} are required in the form
$\varkappa\le\varkappa_0/2$, $\eta+\xi\le\xi_0/2$; then the quantity $\epsilon_2$ of
Theorem~\ref{thm:hyp} is strictly less than $\epsilon_2^0$ also in these applications, in
which it contains terms of the design. Finally, the numbers $C_f$ and $r_f$ of the twist
charts are chosen as in the remark after Lemma~\ref{lem:pb-reduced}: $C_f$ is at least the
constant of the a priori estimate of the fibres, and $r_f$ is determined by the a priori
bounds; requirement \ref{T4r} remains true when $C_f$ is increased and $r_f$ is decreased,
and the numbers of Parts~VI and~VII which depend on them are taken accordingly. The numbers
$C_f$, $r_f$ of a twist chart depend only on the data of Theorem~\ref{thm:hyp} for it, which
are determined by $\rho_1$ and by the strong system, respectively by the model and the
family; they are fixed at the same stage as $\rho_1$, by \ref{O12}. Moreover
the thresholds for the errors of the charts, the radii of the sections, the intervals of
Proposition~\ref{prop:models-passage} and the rectangles of the arrows are decreased as
Lemma~\ref{lem:vi-sections} requires; these are upper bounds of the same kind, in terms
of the same objects, as the bounds which they replace, and they are fixed at the same
stages. For a fold passage the decreased radius $r_0$ of the section depends on the loop of
the design part, on $\tau_{\max}$ and on $\rho_1$, which are fixed after the design part;
the conditions of Proposition~\ref{prop:fx-passage} on the half-width $H$ of the fold strip,
which involve $r_0$, are a part of \ref{O8} with this radius, and its conditions on the
length of the interval\/ $\cI$ are imposed in the last step, together with \ref{O11}.
\item\label{O14} \emph{The amplitude.} Let $c_\varrho>0$ be the minimum of\/ $|\nabla H|$ on
$\overline{\mathcal U^\varrho}$, $\varrho=1,2$. The bound $\bar a$ is so small that every
partial derivative $\partial_{p_i}F$ is at most $c_\varrho/(4\sqrt n)$ in absolute value
on\/ $\T^n\times\overline{\mathcal U^\varrho}$ for all $F\in\Sect(O,\bar a)$; by the Cauchy
estimates of Lemma~\ref{lem:spaces}\,(c) this is an upper bound for $\bar a$ in terms of
$\sigma$, $n$ and $c_\varrho$. Moreover, for every point $p^0$
of\/ $\overline{\mathcal U^\varrho}$ let $M$ be the clock chart near $p^0$ whose clock is the
angle $\pm\theta_i$ with the largest\/ $|\partial_{p_i}H(p^0)|$
\textup{(}Lemma~\ref{lem:pv-chart}\textup{)}. By compactness the numbers $\rho_0$, $\nu_0$ of
Section~\ref{ss:level-function} for these charts can be chosen independent of $p^0$, and
$\bar a$ is so small that the perturbations of the sector satisfy the hypothesis of
Lemma~\ref{lem:level-F} with $r=0$ for all of them, with the number $c_0$ of that lemma
taken $\le\min(1,\nu_0)\,\rho_0/2$ \textup{(}the lemma holds with every smaller
$c_0$\textup{)}; this is again a bound for the norm of $F$ in $X$. The bound for $c_0$ is
used in Lemma~\ref{lem:pv-chart}\,(e).
\item\label{O15} \emph{The rates of the two levels.} For a twist chart on a restricted chart,
that is, at the old walls and at the free turns for $n\ge4$, let $\mu^{(1)}$ be the exponent
of \ref{N1} for the operator $L_0$ of the first elimination, in the time $s$ of the first
chart, let $\mu_f$ be the number of \ref{T4r} of the twist chart, in the time $s'$ of the
restricted chart, and let $s=\kappa_2s'$. We require
\[
 \mu_f\le\kappa_2\,\mu^{(1)} .
\]
The number $1/\kappa_2$ is the small parameter of the second level: $\varkappa$ in
\eqref{eq:turn-second} and $\sqrt{d_0\eta}$ in \eqref{eq:second-scaling}. The exponent
$\mu^{(1)}$ is that of the hyperbolic operator of the first elimination, which is fixed
before this parameter. The number $\mu_f$ is at most the Lipschitz constant $\Lambda$, in
the time $s'$, of the system of the restricted chart on the compact set which contains the
fibres: by \ref{T4r} the distance between a solution on a fibre and its base solution
decreases at least like $e^{-\mu_fs'}$ for all times, and by the lemma of Gronwall it
decreases at most like $e^{-\Lambda s'}$. The number $\Lambda$ is bounded in terms of the
norms of the model of the second level, that is, of the form $\mathsf D_c$ and of the bound
for the norm of the potential $W$ in \eqref{eq:turn-bounded} for a free turn, and of the
corresponding normalized data of Proposition~\ref{prop:senior} for an old wall. So it
suffices to require $\Lambda\le\kappa_2\,\mu^{(1)}$, which is an upper bound for the small
parameter in terms of bounds which are known when it is chosen: for a free turn the model
and the potential of the common pairs are fixed in the step \ref{IV4} before
$\varkappa_a$, and the bound is of the same kind as $\varkappa\le\varkappa_0$,
$\varkappa\le\varkappa_1$ in Remark~\ref{rem:turn-order}\,(2); for an old wall the data of
the model are fixed in the steps \ref{I4}--\ref{III4}, the corrections of the step
\ref{X4}, which are chosen later, are bounded by thresholds which are fixed with these
data, and the bound is of the same kind as the bound $\vartheta\le\eta_0$ for the relative
strength in the step \ref{VIII4}. The requirement says that the rate $\mu^{(1)}/2$ of the strong fibres of the
first elimination, per unit of the time $s'$, is at least one half of the rate of the
fibres of the twist chart; it is used only in Section~\ref{ss:cv-compare}.
\end{enumerate}
}{}
\IfFileExists{sections/49-route-charts.tex}{\section{Route charts}\label{sec:route-charts}

An exclusion chart of Definition~\ref{def:chart} is a system of equations which depends on
an analytic perturbation, and the rank in \ref{Q2} is computed with respect to analytic
directions. The equations of this part are local: they involve the perturbation only near
one of the two routes, and their rank is found by means of perturbations with small
supports, which are not analytic. In this section we set up the corresponding notions. The
equations are defined on an open set of a space $Y$ of functions of finite smoothness on
the real phase space; their differentiability is expressed through smooth
finite-dimensional families; a \emph{route chart} is a system of $m+1$ equations in $m$
unknowns for one route, of full rank with respect to the unknowns and to finitely many
perturbations supported near this route. Two route charts, one for each route, give
exclusion charts of the order $m_1+m_2$
\textup{(}Proposition~\ref{prop:rc-joint}\textup{)}, and a covering argument reduces
condition \ref{C3} to the construction of route charts near every violation
\textup{(}Proposition~\ref{prop:rc-cover}\textup{)}.

\subsection{The space of real perturbations}\label{ss:rc-real}
We keep the setting of Section~\ref{ss:dyn-level}: $H\in\fH$, the routes
$\mathfrak r^1$, $\mathfrak r^2$, the open sets\/ $\mathcal U^1$, $\mathcal U^2$ with
$\overline{\mathcal U^\varrho}\subset U^\varrho$, on whose closures $\nabla H\ne0$. The
closures of\/ $\mathcal U^1$ and\/ $\mathcal U^2$ are disjoint compact subsets of $D$. We
fix an open set\/ $\mathcal U^\circ$ and a function $\chi_\circ$ such that
\[
 \overline{\mathcal U^1}\cup\overline{\mathcal U^2}\subset\mathcal U^\circ,\qquad
 \overline{\mathcal U^\circ}\subset D,\qquad
 \chi_\circ\in C^\infty(\R^n),\quad0\le\chi_\circ\le1,\quad
 \chi_\circ=1\ \text{on }\mathcal U^\circ ,
\]
and the support of $\chi_\circ$ is a compact subset of $D$.

Let $b=20$. We denote by $Y$ the space
of the real functions $\hat F$ on\/ $\T^n\times\R^n$ of class $C^b$ whose derivatives of
orders at most $b$ are bounded, with the norm
\[
 \|\hat F\|_Y=\max_{|\alpha|\le b}\ \sup_{\T^n\times\R^n}|\partial^\alpha\hat F| .
\]
It is a Banach space. The order $b$ is chosen much smaller than the order $k_0$ of the
norms of Parts~III--VII, for a reason which is explained in Section~\ref{ss:pb-twist}: the
charts are continued to the neighbouring perturbations with a small number of derivatives,
while some of the probes are only as smooth as the invariant graphs of the given system,
whose smoothness is of the order $k_0$; any integer between $19$ and $k_{\mathrm K}$ would
do. As before, $X=\cA_\sigma$. The \emph{extension operator} is
\[
 \mathsf e:X\to Y,\qquad(\mathsf eF)(\theta,p)=\chi_\circ(p)\,F(\theta,p)\quad(p\in D),\qquad
 (\mathsf eF)(\theta,p)=0\quad(p\notin D).
\]
By the Cauchy estimates of Lemma~\ref{lem:spaces}\,(c) it is a bounded linear operator, and\/
$\mathsf eF=F$ on\/ $\T^n\times\mathcal U^\circ$.

For $\hat F\in Y$ we consider the Hamiltonian $H+\hat F$ on\/ $\T^n\times D$, its flow
$\phi^t_{\hat F}$, and for $E\in\R$ the sets
\[
 \Lambda_{\hat F,E}=\{H+\hat F=E\},\qquad
 \Reg^\varrho_{\hat F,E}=\Lambda_{\hat F,E}\cap\bigl(\T^n\times\mathcal U^\varrho\bigr).
\]
For $F\in X$ the Hamiltonians $H+F$ and $H+\mathsf eF$ coincide on\/
$\T^n\times\mathcal U^\circ$; hence\/ $\Reg^\varrho_{\mathsf eF,E}=\Reg^\varrho_{F,E}$, and
the two flows coincide as long as the orbits stay over\/ $\mathcal U^\circ$. All the
objects of this part which are associated with the route $\mathfrak r^\varrho$ lie over\/
$\mathcal U^\varrho$.

\begin{lemma}[analytic approximation]\label{lem:rc-dense}
Let $\hat P\in Y$ vanish outside\/ $\T^n\times K$, where $K\subset\mathcal U^\circ$ is
compact. For every $\eps>0$ there is $P\in X$ with\/ $\|\mathsf eP-\hat P\|_Y<\eps$.
\end{lemma}

\begin{proof}
Let\/ $\mathsf K\subset\R^n$ be a closed cube which contains the support of $\chi_\circ$.
We shall take for $P$ the restriction to $\Ks$ of an entire function on\/
$\C^n\times\C^n$ which has the period one in the angles and is real at real points; such a
restriction belongs to $X$. Since $\chi_\circ=1$ on the open set\/ $\mathcal U^\circ$, which
contains $K$, we have $\hat P=\chi_\circ\hat P$. Hence\/
$\mathsf eP-\hat P=\chi_\circ\,(P-\hat P)$ on\/ $\T^n\times D$, both functions vanish
outside this set, and
\[
 \|\mathsf eP-\hat P\|_Y\le C_\chi\,\|P-\hat P\|_{C^b(\T^n\times\mathsf K)}
\]
with a constant $C_\chi$ which depends on $\chi_\circ$ and $b$. It remains to approximate
$\hat P$ in $C^b(\T^n\times\mathsf K)$ by such entire functions.

\emph{Smoothing.} The function $\hat P$ has a compact support modulo the periods, so its
derivatives of orders at most $b$ are uniformly continuous. Hence its convolutions with a
smooth approximate unit converge to it in $C^b(\T^n\times\R^n)$; they are of class
$C^\infty$, periodic in $\theta$, and vanish for $p$ outside a compact set. Let $\hat P_1$
be one of them with\/ $\|\hat P_1-\hat P\|_{C^b}<\frac13\eps/C_\chi$.

\emph{Truncation.} Let $\hat P_1=\sum_{k\in\Z^n}c_k(p)\,e^{2\pi ik\cdot\theta}$. The
coefficients are smooth functions with supports in one compact set, $c_{-k}=\bar c_k$, and
for every $N$ the derivatives of $c_k$ of orders at most $b$ are bounded by $C_N|k|^{-N}$,
by integration by parts in $\theta$. Hence the series converges in $C^b$, and there is a
finite symmetric set\/ $\mathsf S\subset\Z^n$ such that the sum $\hat P_2$ over\/ $\mathsf S$
satisfies\/ $\|\hat P_2-\hat P_1\|_{C^b}<\frac13\eps/C_\chi$.

\emph{Polynomials.} Let $c$ be a smooth function on\/ $\R^n$ with compact support and let
$g_\tau$ be the Gaussian density with the variance $\tau$. Then $c*g_\tau\to c$ in $C^b$ as
$\tau\to0$, the function $c*g_\tau$ extends to an entire function on\/ $\C^n$, and its
Taylor polynomials at the origin converge to it uniformly on the compact subsets of\/
$\C^n$, hence in $C^b(\mathsf K)$. Thus every $c_k$, $k\in\mathsf S$, is approximated in
$C^b(\mathsf K)$ by polynomials $q_k$ with complex coefficients, and we may take
$q_{-k}=\bar q_k$, replacing $q_k$ by $\frac12(q_k+\overline{q_{-k}})$. Let
\[
 P(\theta,p)=\sum_{k\in\mathsf S}q_k(p)\,e^{2\pi ik\cdot\theta} .
\]
This is an entire function of $(\theta,p)\in\C^n\times\C^n$, of period one in the angles
and real at real points, and if the polynomials are close enough to the coefficients, then
$\|P-\hat P_2\|_{C^b(\T^n\times\mathsf K)}<\frac13\eps/C_\chi$.
\end{proof}

\subsection{Regular maps}\label{ss:rc-regular}
A \emph{smooth family} in an open set\/ $\hat U\subset Y$ is a map $\gamma:G\to\hat U$,
where $G$ is an open subset of some\/ $\R^q$, $q\ge0$, which is infinitely differentiable as
a map into the Banach space $Y$. For such a family the function
\[
 \Gamma(e,\theta,p)=\gamma(e)(\theta,p)
\]
has continuous partial derivatives $\partial_e^\alpha\partial_{(\theta,p)}^\beta\Gamma$ for
all $\alpha$ and for\/ $|\beta|\le b$, bounded locally uniformly in $e$: the derivative
$\partial^\alpha_e\gamma(e)$ is an element of $Y$ which depends continuously on $e$ in the
norm of $Y$. In particular\/ $\Gamma$ is of class $C^b$ in all the variables.

\begin{definition}[regular maps]\label{def:rc-regular}
Let\/ $\hat U\subset Y$ and $W\subset\R^N$ be open, let\/ $\mathcal D$ be an open subset
of\/ $\hat U\times W$, and let $1\le k\le b$. A map\/ $\Phi:\mathcal D\to\R^{N'}$ is
\emph{$k$-regular} if for every smooth family $\gamma:G\to\hat U$ the map
\[
 (e,x)\longmapsto\Phi\bigl(\gamma(e),x\bigr)
\]
is of class $C^k$ on the open set of the pairs $(e,x)\in G\times W$ with
$(\gamma(e),x)\in\mathcal D$. A $1$-regular map is called \emph{regular}. The same
definition is used for maps into a manifold and for $W$ an open subset of a manifold, by
means of local coordinates.
\end{definition}

For $(\hat F,x)\in\mathcal D$ and $\hat P\in Y$ the \emph{first variation} of\/ $\Phi$ is
\[
 \dvar\Phi(\hat F,x)[\hat P]=\frac d{du}\,\Phi(\hat F+u\hat P,x)\Big|_{u=0},
\]
if the derivative exists.

\begin{lemma}[regular maps have continuous first variations]\label{lem:rc-regular}
Let\/ $\Phi:\mathcal D\to\R^{N'}$ be regular.
\begin{enumerate}[label=\textup{(\alph*)},leftmargin=*]
\item $\Phi$ is continuous, the derivative $D_x\Phi$ exists and is continuous on\/
$\mathcal D$.
\item For every $(\hat F,x)\in\mathcal D$ the first variation
$\dvar\Phi(\hat F,x)[\hat P]$ exists for all $\hat P\in Y$ and is linear in $\hat P$.
\item The map $(\hat F,x,\hat P)\mapsto\dvar\Phi(\hat F,x)[\hat P]$ is continuous on\/
$\mathcal D\times Y$.
\item For every smooth family $\gamma$ and every index $i$,
\[
 \frac{\partial}{\partial e_i}\,\Phi\bigl(\gamma(e),x\bigr)
 =\dvar\Phi\bigl(\gamma(e),x\bigr)\bigl[\partial_{e_i}\gamma(e)\bigr] .
\]
\end{enumerate}
\end{lemma}

\begin{proof}
(b) Let $\hat P_1,\hat P_2\in Y$. The family
$\gamma(u_1,u_2)=\hat F+u_1\hat P_1+u_2\hat P_2$ is smooth, so
$\psi(u_1,u_2)=\Phi(\gamma(u_1,u_2),x)$ is of class $C^1$ near the origin. Hence the
variations $\dvar\Phi[\hat P_i]=\partial_{u_i}\psi(0)$ exist, and by the chain rule for
$\psi$
\[
 \dvar\Phi[c_1\hat P_1+c_2\hat P_2]=\frac d{du}\,\psi(c_1u,c_2u)\Big|_{u=0}
 =c_1\,\dvar\Phi[\hat P_1]+c_2\,\dvar\Phi[\hat P_2] .
\]

(d) Let $e_0\in G$, $\hat F_0=\gamma(e_0)$, and let $c(u)=\gamma(e_0+u\mathbf e_i)$, where\/
$\mathbf e_i$ is the $i$-th basis vector. By Taylor's formula in the Banach space $Y$,
\[
 c(u)=\hat F_0+u\hat P+u^2\kappa(u),\qquad\hat P=\partial_{e_i}\gamma(e_0),\qquad
 \kappa(u)=\int_0^1(1-t)\,c''(tu)\,dt ,
\]
and $\kappa$ is a smooth map into $Y$. The family
$\Gamma_1(u,w)=\hat F_0+u\hat P+w\,\kappa(u)$ is smooth and has values in\/ $\hat U$ for
small $(u,w)$; let $g(u,w)=\Phi(\Gamma_1(u,w),x)$, a function of class $C^1$. Then
$\Phi(c(u),x)=g(u,u^2)$, and its derivative at $u=0$ is
$\partial_ug(0,0)=\dvar\Phi(\hat F_0,x)[\hat P]$.

(a), (c) Let $(\hat F_j,x_j,\hat P_j)\to(\hat F,x,\hat P)$ in\/ $\mathcal D\times Y$. It
suffices to find a subsequence along which
\begin{equation}\label{eq:rc-three}
 \Phi(\hat F_j,x_j)\to\Phi(\hat F,x),\qquad D_x\Phi(\hat F_j,x_j)\to D_x\Phi(\hat F,x),\qquad
 \dvar\Phi(\hat F_j,x_j)[\hat P_j]\to\dvar\Phi(\hat F,x)[\hat P];
\end{equation}
indeed, the same then applies to every subsequence of the given sequence, which proves
the convergence of the whole sequence. The derivative $D_x\Phi$ exists because the
constant family is smooth. Passing to a subsequence we may assume that
\[
 \|\hat F_j-\hat F\|_Y+\|\hat P_j-\hat P\|_Y\le2^{-j^2}\qquad(j\ge1).
\]
Let $\beta$ be a smooth function on\/ $\R$ with support in $(-\frac18,\frac18)$ and
$\beta(0)=1$, and let $\beta_j(t)=\beta(2^jt-1)$. The support of $\beta_j$ lies in the
interval\/ $|t-2^{-j}|<2^{-j-3}$, these intervals are pairwise disjoint, and
$\beta_j(2^{-j})=1$. For $j_0\ge1$ put
\[
 A(t)=\hat F+\sum_{j\ge j_0}\beta_j(t)\,(\hat F_j-\hat F),\qquad
 V(t)=\hat P+\sum_{j\ge j_0}\beta_j(t)\,(\hat P_j-\hat P)\qquad(t\in\R).
\]
Near every $t\ne0$ at most one term of each sum does not vanish. The derivative of order
$l$ of the term with the index $j$ has the norm at most
$\|\beta^{(l)}\|_\infty\,2^{jl-j^2}$ and vanishes for $t<\frac78\,2^{-j}$. Hence, for
every $l$, the derivative of order $l$ of the sums at a point $t>0$ is bounded by
$C_l\,2^{j(l+1)-j^2}\,t$ with $j\ge\log_2(1/t)-1$, which is $o(t)$ as $t\to0$, and the sums
vanish for $t\le0$. By induction on $l$ it follows that $A$ and $V$ are smooth maps of\/
$\R$ into $Y$ all of whose derivatives vanish at $t=0$. Moreover
\[
 A(0)=\hat F,\quad V(0)=\hat P,\qquad A(2^{-j})=\hat F_j,\quad V(2^{-j})=\hat P_j\quad
 (j\ge j_0),
\]
and for large $j_0$ the values of $A$ lie in\/ $\hat U$. The family
$\gamma(t,u)=A(t)+u\,V(t)$ is smooth, and $g(t,u,x')=\Phi(\gamma(t,u),x')$ is of class
$C^1$ near $(0,0,x)$. Now
\begin{gather*}
 \Phi(\hat F_j,x_j)=g(2^{-j},0,x_j),\qquad D_x\Phi(\hat F_j,x_j)=D_{x'}g(2^{-j},0,x_j),\\
 \dvar\Phi(\hat F_j,x_j)[\hat P_j]=\partial_ug(2^{-j},0,x_j),
\end{gather*}
because $\gamma(2^{-j},u)=\hat F_j+u\hat P_j$. These three quantities converge to
$g(0,0,x)$, to $D_{x'}g(0,0,x)$ and to $\partial_ug(0,0,x)$, which are the right-hand
sides of \eqref{eq:rc-three}.
\end{proof}

Thus a regular map has the regularity \ref{Q1} with respect to the space $Y$. Assertion
(d) for a family with one parameter is the chain rule along a curve, which we state
separately.

\begin{corollary}[chain rule along a curve]\label{lem:rc-curve}
Let\/ $\Phi:\mathcal D\to\R^{N'}$ be regular, let $u\mapsto\hat F_u$ be an infinitely
differentiable curve in\/ $\hat U$, defined for small\/ $|u|$, and let
$(\hat F_0,x)\in\mathcal D$. Then
\[
 \frac d{du}\,\Phi(\hat F_u,x)\Big|_{u=0}
 =\dvar\Phi(\hat F_0,x)\bigl[\partial_u\hat F_u|_{u=0}\bigr] .
\]
\end{corollary}

The curve need not be a straight line; this is used for the probes of
Section~\ref{sec:probes}, which are not linear in their parameter.

\begin{lemma}[calculus of regular maps]\label{lem:rc-calculus}
\begin{enumerate}[label=\textup{(\alph*)},leftmargin=*]
\item \emph{Composition.} Let\/ $\Phi:\mathcal D\to W'$ be $k$-regular, where
$W'\subset\R^{N'}$ is open, and let\/ $\Psi:\mathcal D'\to\R^{N''}$ be $k$-regular on an open
subset\/ $\mathcal D'$ of\/ $\hat U\times W\times W'$. Then
$(\hat F,x)\mapsto\Psi(\hat F,x,\Phi(\hat F,x))$ is $k$-regular on its domain, which is
open. In particular sums and products of $k$-regular maps and their compositions with maps
of class $C^k$ are $k$-regular.
\item \emph{Evaluation.} For\/ $|\beta|\le b-k$ the map
$(\hat F,\theta,p)\mapsto\partial^\beta\hat F(\theta,p)$ is $k$-regular on
$Y\times\T^n\times\R^n$.
\item \emph{Derivatives.} If\/ $\Phi$ is $k$-regular and $k\ge2$, then $D_x\Phi$ is
$(k-1)$-regular.
\item \emph{Implicit functions.} Let\/ $\mathcal D$ be an open subset of\/
$\hat U\times W\times\R^{N'}$, let\/ $\Phi:\mathcal D\to\R^{N'}$ be $k$-regular,
$\Phi(\hat F_0,x_0,y_0)=0$, and let $D_y\Phi(\hat F_0,x_0,y_0)$ be invertible. Then there
are open neighbourhoods\/ $\hat U_0$ of $\hat F_0$, $W_0$ of $x_0$, $O$ of $y_0$ and a
$k$-regular map $\mathsf y:\hat U_0\times W_0\to O$ such that, for
$(\hat F,x)\in\hat U_0\times W_0$, the point $\mathsf y(\hat F,x)$ is the only solution $y\in O$
of the equation\/ $\Phi(\hat F,x,y)=0$.
\item \emph{Flows.} Let\/ $\mathcal D$ be an open subset of\/
$\hat U\times W\times\R\times\R^{N'}$ and let\/ $\mathsf X:\mathcal D\to\R^{N'}$ be
$k$-regular. For the equation $\dot z=\mathsf X(\hat F,x,t,z)$ let
$\mathsf z(\hat F,x,t_0,t_1,z_0)$ be the value at $t_1$ of the solution with the value $z_0$
at $t_0$. Then\/ $\mathsf z$ is defined on an open subset of\/
$\hat U\times W\times\R\times\R\times\R^{N'}$ and is $k$-regular.
\end{enumerate}
\end{lemma}

\begin{proof}
(a) By Lemma~\ref{lem:rc-regular}\,(a) the map $\Phi$ is continuous, so the domain is open.
For a smooth family the maps $(e,x)\mapsto\Phi(\gamma(e),x)$ and
$(e,x,y)\mapsto\Psi(\gamma(e),x,y)$ are of class $C^k$, and so is their composition. (b)
Let $\gamma$ be a smooth family. By the remark before Definition~\ref{def:rc-regular} the
function $\Gamma(e,\theta,p)=\gamma(e)(\theta,p)$ has continuous partial derivatives
$\partial^\alpha_e\partial^{\beta'}_{(\theta,p)}\Gamma$ for all $\alpha$ and\/ $|\beta'|\le b$.
Hence for\/ $|\beta|\le b-k$ the function $\partial^\beta_{(\theta,p)}\Gamma$ has continuous
partial derivatives of all orders at most $k$ with respect to $(e,\theta,p)$, that is, it is
of class $C^k$; this is the $k$-regularity of the map
$(\hat F,\theta,p)\mapsto\partial^\beta\hat F(\theta,p)$. (c) The derivative with respect
to $x$ of a function of class $C^k$ of $(e,x)$ is of class $C^{k-1}$.

(d) Let $A=D_y\Phi(\hat F_0,x_0,y_0)$. By Lemma~\ref{lem:rc-regular}\,(a), applied with
$(x,y)$ in the role of $x$, the maps\/ $\Phi$ and $D_y\Phi$ are continuous on\/
$\mathcal D$. Hence there are a closed ball $\bar O$ about $y_0$ and neighbourhoods\/
$\hat U_0$, $W_0$ with\/ $\hat U_0\times W_0\times\bar O\subset\mathcal D$ such that
$\|\id-A^{-1}D_y\Phi\|\le\frac12$ on this set and\/
$|A^{-1}\Phi(\hat F,x,y_0)|$ is less than a quarter of the radius of the ball for
$(\hat F,x)\in\hat U_0\times W_0$. Then $y\mapsto y-A^{-1}\Phi(\hat F,x,y)$ is a contraction
of\/ $\bar O$ into its interior $O$, with the constant $\frac12$; its fixed point
$\mathsf y(\hat F,x)$ is the only zero of\/ $\Phi(\hat F,x,\cdot)$ in $\bar O$, and
$D_y\Phi$ is invertible at it. Let $\gamma$ be a smooth family in\/ $\hat U_0$. The
function\/ $\Phi_\gamma(e,x,y)=\Phi(\gamma(e),x,y)$ is of class $C^k$, the point
$\mathsf y(\gamma(e),x)$ is its only zero in $O$, and $D_y\Phi_\gamma$ is invertible there;
by the classical implicit function theorem $(e,x)\mapsto\mathsf y(\gamma(e),x)$ is of
class $C^k$.

(e) By Lemma~\ref{lem:rc-regular}\,(a) the maps\/ $\mathsf X$ and $D_z\mathsf X$ are
continuous on\/ $\mathcal D$; so $\mathsf X$ is locally Lipschitz in $z$, locally uniformly
with respect to the other variables, the solutions exist and are unique, and by the
lemma of Gronwall the domain of\/ $\mathsf z$ is open and\/ $\mathsf z$ is continuous. For
a smooth family the field $(e,x,t,z)\mapsto\mathsf X(\gamma(e),x,t,z)$ is of class $C^k$,
$k\ge1$, and by the theorem on the differentiable dependence of the solutions on the
initial data and on the parameters \cite[Chapter~V]{Hartman02} the map
$(e,x,t_0,t_1,z_0)\mapsto\mathsf z(\gamma(e),x,t_0,t_1,z_0)$ is of class $C^k$.
\end{proof}

\subsection{Route charts}\label{ss:rc-charts}

\begin{definition}[route chart]\label{def:rc-chart}
Let $\varrho\in\{1,2\}$ and let $m\ge0$ be an integer. A \emph{route chart of order $m$ for
the route $\mathfrak r^\varrho$} is a regular map
\[
 \hat Q:\hat U\times B\times J\longrightarrow\R^{m+1},
\]
where\/ $\hat U\subset Y$, $B\subset\R^m$ and $J\subset\R$ are open \textup{(}$B$ is a point
if $m=0$\textup{)}, together with a finite list of \emph{probes}
$\hat P_1,\dots,\hat P_\ell\in Y$, such that:
\begin{enumerate}[label=\textup{(R\arabic*)},leftmargin=*]
\item\label{rc-R1} \emph{Locality.} If $\hat F,\hat F'\in\hat U$ coincide on\/
$\T^n\times\mathcal U^\varrho$, then $\hat Q(\hat F,x,E)=\hat Q(\hat F',x,E)$ for all $x$
and $E$; and every probe vanishes outside\/ $\T^n\times K$ for a compact set
$K\subset\mathcal U^\varrho$.
\item\label{rc-R2} \emph{Rank.} At every point $(\hat F,x,E)$ of\/ $\hat U\times B\times J$ the
linear map
\[
 \R^\ell\times\R^m\longrightarrow\R^{m+1},\qquad
 (s,\xi)\longmapsto\sum_{\nu=1}^\ell s_\nu\,\dvar\hat Q(\hat F,x,E)[\hat P_\nu]
 +D_x\hat Q(\hat F,x,E)\,\xi ,
\]
is surjective.
\end{enumerate}
The \emph{shadow} of the route chart is the set
\[
 \cZ(\hat Q)=\bigl\{(F,E)\in X\times\R:\ \mathsf eF\in\hat U,\ E\in J,\
 \hat Q(\mathsf eF,x,E)=0\ \text{for some }x\in B\bigr\}.
\]
\end{definition}

In \ref{rc-R2} the variations are taken at a fixed energy, as in \ref{Q2}; here a point of\/
$B\times J$ plays the role of the variable $x$ of Definition~\ref{def:rc-regular}. By
\ref{rc-R1}, $\dvar\hat Q(\hat F,x,E)[\hat P]=0$ for every $\hat P\in Y$ which vanishes on\/
$\T^n\times\mathcal U^\varrho$. Route charts are obtained from the following remark.

\begin{lemma}\label{lem:rc-shrink}
Let\/ $\hat Q:\hat U\times B\times J\to\R^{m+1}$ be a regular map which satisfies the first
part of \ref{rc-R1}, let $\hat P_1,\dots,\hat P_\ell$ satisfy the second part, and suppose
that the map of \ref{rc-R2} is surjective at one point $(\hat F_0,x_0,E_0)$. Then there are
open neighbourhoods\/ $\hat U_0$, $B_0$, $J_0$ of $\hat F_0$, $x_0$, $E_0$ such that the
restriction of\/ $\hat Q$ to\/ $\hat U_0\times B_0\times J_0$, with the same probes, is a
route chart.
\end{lemma}

\begin{proof}
By Lemma~\ref{lem:rc-regular} the coefficients of the linear map of \ref{rc-R2} depend
continuously on the point, and the set of the surjective linear maps is open.
\end{proof}

\begin{proposition}[the joint chart]\label{prop:rc-joint}
Let\/ $\hat Q^1$ and\/ $\hat Q^2$ be route charts of the orders $m_1$ and $m_2$ for the
routes $\mathfrak r^1$ and $\mathfrak r^2$. Then there is a countable family
$(Q_j)_{j\in\N}$ of exclusion charts of the order $m_1+m_2$, in the sense of
Definition~\textup{\ref{def:chart}}, such that
\[
 \cZ(\hat Q^1)\cap\cZ(\hat Q^2)\subset\bigcup_{j\in\N}\cZ(Q_j).
\]
\end{proposition}

\begin{proof}
Let\/ $\hat Q^\varrho$ be defined on\/ $\hat U^\varrho\times B^\varrho\times J^\varrho$, with
the probes $\hat P^\varrho_\nu$, $1\le\nu\le\ell_\varrho$. Let
\[
 U=\mathsf e^{-1}(\hat U^1\cap\hat U^2),\qquad B=B^1\times B^2\subset\R^{m_1+m_2},\qquad
 J=J^1\cap J^2 ,
\]
and for $(F,x,E)\in U\times B\times J$, $x=(x^1,x^2)$, let
\[
 Q(F,x,E)=\bigl(\hat Q^1(\mathsf eF,x^1,E),\ \hat Q^2(\mathsf eF,x^2,E)\bigr)
 \in\R^{m_1+m_2+2} .
\]
The set $U$ is open in $X$. By Lemma~\ref{lem:rc-regular} the map $Q$ is continuous, the
derivatives $D_xQ$ and $\partial_EQ$ exist and are continuous, and since\/
$\mathsf e(F+sP)=\mathsf eF+s\,\mathsf eP$ the first variation of $Q$ in a direction
$P\in X$ exists,
\[
 \dvar Q(F,x,E)[P]=\bigl(\dvar\hat Q^1(\mathsf eF,x^1,E)[\mathsf eP],\
 \dvar\hat Q^2(\mathsf eF,x^2,E)[\mathsf eP]\bigr),
\]
it is linear in $P$ and continuous in $(F,x,E,P)$. Thus $Q$ satisfies \ref{Q1}.

Let $y_0=(F_0,x_0,E_0)$ be a point of\/ $U\times B\times J$. For directions
$\hat P^\varrho_\nu{}'\in Y$ consider the linear map
\begin{equation}\label{eq:rc-joint}
 (s^1,s^2,\xi^1,\xi^2)\longmapsto\sum_{\varrho=1,2}\ \sum_{\nu\le\ell_\varrho}s^\varrho_\nu\,
 \bigl(\dvar\hat Q^1[\hat P^\varrho_\nu{}'],\ \dvar\hat Q^2[\hat P^\varrho_\nu{}']\bigr)
 +\bigl(D_{x^1}\hat Q^1\,\xi^1,\ D_{x^2}\hat Q^2\,\xi^2\bigr),
\end{equation}
where the variations and the derivatives are taken at the points
$(\mathsf eF_0,x^\varrho_0,E_0)$. For $\hat P^\varrho_\nu{}'=\hat P^\varrho_\nu$ it is
surjective. Indeed, the probe $\hat P^1_\nu$ vanishes outside\/ $\T^n\times K$ with a compact
set $K\subset\mathcal U^1$, hence on\/ $\T^n\times\mathcal U^2$, so
$\dvar\hat Q^2[\hat P^1_\nu]=0$ by \ref{rc-R1}, and similarly
$\dvar\hat Q^1[\hat P^2_\nu]=0$; so the map is the direct sum of the two maps of \ref{rc-R2},
which are surjective. The set of the surjective linear maps is open, and the coefficients
of \eqref{eq:rc-joint} depend continuously on the directions, by
Lemma~\ref{lem:rc-regular}\,(c). By Lemma~\ref{lem:rc-dense} there are
$P^\varrho_\nu\in X$ such that \eqref{eq:rc-joint} is surjective for
$\hat P^\varrho_\nu{}'=\mathsf eP^\varrho_\nu$; the off-diagonal blocks need not vanish any
more. With these directions \eqref{eq:rc-joint} is the map of \ref{Q2} for $Q$ at the
point $y_0$. By \ref{Q1} its coefficients depend continuously on the point, so there are
open neighbourhoods $U'$, $B'$, $J'$ of $F_0$, $x_0$, $E_0$ with
$U'\times B'\times J'\subset U\times B\times J$ on which the map of \ref{Q2} is surjective.
The restriction of $Q$ to $U'\times B'\times J'$, with the directions $P^\varrho_\nu$, is an
exclusion chart of the order $m_1+m_2$.

The sets $U'\times B'\times J'$ obtained in this way for all the points $y_0$ cover\/
$U\times B\times J$. This is a subset of the separable metric space
$X\times\R^{m_1+m_2}\times\R$ \textup{(}Lemma~\ref{lem:spaces}\,(a)\textup{)}, so countably
many of them, with the charts $Q_j$, cover it. If
$(F,E)\in\cZ(\hat Q^1)\cap\cZ(\hat Q^2)$, then\/ $\mathsf eF\in\hat U^1\cap\hat U^2$,
$E\in J$, and there are $x^\varrho\in B^\varrho$ with\/
$\hat Q^\varrho(\mathsf eF,x^\varrho,E)=0$; the point $(F,(x^1,x^2),E)$ lies in the domain of
some $Q_j$ and is a zero of it, so $(F,E)\in\cZ(Q_j)$.
\end{proof}

The proof shows where the two routes are used: the two surplus equations of an exclusion
chart come from one surplus equation on each route, and the two groups of equations are
varied independently because the routes lie over disjoint sets of actions. After the
approximation the analytic directions act on both groups; only the rank matters.

\begin{proposition}[covering]\label{prop:rc-cover}
For $\varrho=1,2$ let\/ $\mathcal R^\varrho$ be a topological space with a countable base
and\/ $\pr_\varrho:\mathcal R^\varrho\to X\times\R$ a map, not necessarily continuous.
Suppose that every $v\in\mathcal R^\varrho$ has a neighbourhood $N_v$ in\/
$\mathcal R^\varrho$ and a route chart\/ $\hat Q_v$ for the route $\mathfrak r^\varrho$ such
that
\[
 \pr_\varrho(N_v)\subset\cZ(\hat Q_v).
\]
Then there is a countable family $(Q_j)$ of exclusion charts such that
\[
 \pr_1(\mathcal R^1)\cap\pr_2(\mathcal R^2)\subset\bigcup_j\cZ(Q_j).
\]
\end{proposition}

\begin{proof}
A space with a countable base has the property of Lindel\"of: the interiors of the sets
$N_v$ cover\/ $\mathcal R^\varrho$, so there are points $v^\varrho_i$, $i\in\N$, such that
the sets $N_{v^\varrho_i}$ cover\/ $\mathcal R^\varrho$. For every pair $(i,i')$ let
$(Q_{i,i',j})_j$ be the family of Proposition~\ref{prop:rc-joint} for the route charts
$\hat Q_{v^1_i}$ and\/ $\hat Q_{v^2_{i'}}$. If $(F,E)=\pr_1(v)=\pr_2(v')$, then
$v\in N_{v^1_i}$ and $v'\in N_{v^2_{i'}}$ for some $i$, $i'$, hence
$(F,E)\in\cZ(\hat Q_{v^1_i})\cap\cZ(\hat Q_{v^2_{i'}})$, and $(F,E)$ lies in the shadow of
some $Q_{i,i',j}$.
\end{proof}

In the applications\/ $\mathcal R^\varrho$ is a space of \emph{records}: a record consists
of a pair $(F,E)$, of a violation of an exclusion hypothesis on the route
$\mathfrak r^\varrho$ at this pair, and of the data which certify it; $\pr_\varrho$ sends
the record to $(F,E)$. The route chart of a record is constructed near it in
Sections~\ref{sec:periodic}--\ref{sec:words-charts}; the topology of the records and the
neighbourhoods $N_v$ are the subject of Section~\ref{sec:covering}. The point of the
proposition is that the set of the pairs $(F,E)$ which admit a record need not be open or
measurable, that the records need not depend continuously on $(F,E)$, and that the route
chart of a record vanishes at all the records of its neighbourhood, although the shadow of
a chart is not an open set.
}{}
\IfFileExists{sections/50-probes.tex}{\section{Frozen charts and probes}\label{sec:probes}

The charts of Parts~III, VI and~VII are constructed for one perturbation. Their coordinate
changes depend on it through finitely many Fourier coefficients and through its norms, and
they are not differentiable functions of it. In this section a chart is continued to the
neighbouring data by keeping its coordinate map, the \emph{frame}, and recomputing only the
level function; the invariant graphs, their coordinates, the restricted systems and the
fibres are then recomputed by the same construction, with the same cut-off functions. The
objects obtained in this way depend regularly on the data in the sense of
Definition~\ref{def:rc-regular}, and they depend on the perturbation only near a compact
part of the route. The second part of the section describes the \emph{probes}: perturbations
supported in a small box which change the transition maps through the box by a prescribed
Hamiltonian vector field, to the first order, and change nothing else. The last subsection
compares the invariant sets and the asymptotic orbits of one system with the frozen objects.

Throughout the section $H\in\fH$ is fixed, $m=n-1$, and a route $\mathfrak r^\varrho$ with
the open set\/ $\mathcal U^\varrho$ of Section~\ref{ss:dyn-level} is fixed; we write
$\Reg_{\hat F,E}=\Reg^\varrho_{\hat F,E}$. We use the space $Y$, the extension operator
$\mathsf e$ and the set\/ $\mathcal U^\circ\supset\overline{\mathcal U^\varrho}$ on which
$\mathsf eF=F$ (Section~\ref{ss:rc-real}), the smooth families and the regular maps of
Section~\ref{ss:rc-regular}. A \emph{centre} is a pair $(F_0,E_0)$, where $F_0$ belongs to
the sector and $E_0\in\cI$. All the neighbourhoods and constants below may depend on the
centre and on the charts which are considered. We write $b$ for the order of the norm of
$Y$.

\subsection{Notation}\label{ss:pb-notation}

\emph{Clock coordinates.} Let $M$ be an integer clock chart near a point of
$\overline{\mathcal U^\varrho}$, with the numbers $\rho_0$, $\nu_0$, the ball\/ $\Ball_*$, the
interval\/ $\cI_*$ and the set\/ $\mathcal N_*$ of Section~\ref{ss:level-function}. Since
$M\in GL(n,\Z)$, the map $(\theta,p)\mapsto(x,t,z,P)$, $(x,t)=M\theta$,
$p=\sum_{i\le m}z_ik_i+Pk_n$, is a diffeomorphism of\/ $\T^n\times\R^n$ onto
$\T^m\times\T\times\R^m\times\R$, and $p\cdot d\theta=z\cdot dx+P\,dt$. For a function
$\hat F$ on\/ $\T^n\times\R^n$ we write $\hat F^M$ for its expression in these coordinates
and
\[
 \mathbf H_{\hat F}=H^M+\hat F^M .
\]
We assume that the level function $h_{F_0}$ of Lemma~\ref{lem:level-F} is defined on
$\T^m\times\T\times\Ball_*\times\cI_*$, that is,
$\|F_0\|_{C^2(\T^n\times\mathcal N_*)}\le c_0$ for the number $c_0$ of this lemma with $r=0$,
as in all the charts of Parts~III--VII; the same is assumed for the perturbations $F$ of the
sector which occur below. By the proof of Lemma~\ref{lem:level-F}, for such $F$
\begin{equation}\label{eq:pb-monotone}
 \partial_P\mathbf H_F(x,t,z,P)\ge\nu_0\qquad\text{if }z\in\Ball_*,\ E\in\cI_*,\
 |P+h(z,E)|\le\rho_0 ,
\end{equation}
and $h_F$ is analytic. For $(x,t,z)$ and $E$ the \emph{level point} $\ell_E(x,t,z)$ is the
point of the phase space with the coordinates $(x,t,z,-h_{F_0}(x,t,z,E))$.

\emph{Hamiltonian fields.} On a manifold with a symplectic form $\omega$ the Hamiltonian
field $X^\omega_f$ of a function $f$ is defined by $\iota_{X^\omega_f}\omega=-df$. For
$\omega=dz\wedge dx$ this gives $X_f=(\partial_zf,-\partial_xf)$ in the coordinates $(x,z)$,
so that the reduced system \eqref{eq:reduced-system} is $\dot y=X_{h_F(\cdot,t,\cdot,E)}(y)$,
$y=(x,z)$, and for $\omega=d\vartheta$ with $\vartheta=J\,dY$ the system of a chart is the
Hamiltonian system of Definition~\ref{def:ring-reduced}. If\/ $\phi:(M_1,\omega_1)\to
(M_2,\omega_2)$ is a local diffeomorphism with $\phi^*\omega_2=\omega_1$, then
\begin{equation}\label{eq:pb-natural}
 D\phi\,X^{\omega_1}_{f\circ\phi}=X^{\omega_2}_f\circ\phi ,
\end{equation}
because $\omega_2(D\phi\,X^{\omega_1}_{f\circ\phi},D\phi\,\eta)
=\omega_1(X^{\omega_1}_{f\circ\phi},\eta)=-df(D\phi\,\eta)$ for every tangent vector $\eta$.
The transition maps $\Phi_{t,t'}$ of a time-dependent Hamiltonian system of class $C^2$,
from the time $t$ to the time $t'$, preserve $\omega$: the derivative of
$\Phi_{t,t'}^*\omega$ with respect to $t'$ is $\Phi_{t,t'}^*(d\,\iota_{X_{t'}}\omega)=0$.

\emph{Regularity.} By the remark before Definition~\ref{def:rc-regular}, for a smooth
family $\gamma:G\to Y$ the function $(e,\theta,p)\mapsto\gamma(e)(\theta,p)$ is of class
$C^b$ in all the variables. We say that a function $\Phi(\hat F,E,w)$ of $\hat F$ in an open
set of $Y$, of $E$ and of finitely many further variables $w$ is \emph{of class $C^q$ along
smooth families} if $(e,E,w)\mapsto\Phi(\gamma(e),E,w)$ is of class $C^q$ for every smooth
family $\gamma$. This is the $q$-regularity of Definition~\ref{def:rc-regular}, with
$(E,w)$ in the role of $x$; a function of class $C^q$ along smooth families and its
derivatives with respect to $(E,w)$ of orders at most $q-1$ are regular, hence continuous
and with continuous first variations (Lemma~\ref{lem:rc-regular}).

\begin{lemma}[the level function near $\mathsf eF_0$]\label{lem:pb-level}
Let $\mathsf K\subset\T^m\times\T\times\Int\Ball_*\times\Int\cI_*$ be compact, and suppose
that $\ell_E(x,t,z)\in\T^n\times\mathcal U^\varrho$ for $(x,t,z,E)\in\mathsf K$. There are an
open neighbourhood $W_{\mathsf K}$ of\/ $\mathsf K$ and numbers $\eta\in(0,\rho_0/2]$,
$\delta>0$ with the following properties, where a \emph{segment} is a set
\[
 \sigma(x,t,z,E)=\bigl\{(x,t,z,P):\ |P+h_{F_0}(x,t,z,E)|\le\eta\bigr\},\qquad
 (x,t,z,E)\in W_{\mathsf K} .
\]
\begin{enumerate}[label=\textup{(\alph*)},leftmargin=*]
\item The segments lie in $\T^n\times\mathcal U^\varrho$ and in\/ $\mathcal N_*$. Let
$q\ge1$ and let $\hat F$ be a function of class $C^q$ on\/ $\T^n\times\R^n$ with bounded
derivatives such that\/ $\|\hat F-\mathsf eF_0\|_{C^1}<\delta$. Then
$\partial_P\mathbf H_{\hat F}\ge\nu_0/2$ on the segments, and for
$(x,t,z,E)\in W_{\mathsf K}$ the equation $\mathbf H_{\hat F}(x,t,z,-h)=E$ has exactly one
solution $h=h_{\hat F}(x,t,z,E)$ with\/ $|h-h_{F_0}(x,t,z,E)|<\eta$. The function
$h_{\hat F}$ is of class $C^q$ on $W_{\mathsf K}$, and $h_{\mathsf eF_0}=h_{F_0}$.
\item If\/ $F$ belongs to the sector and $\|\mathsf eF-\mathsf eF_0\|_{C^1}<\delta$, then
$h_{\mathsf eF}=h_F$ on $W_{\mathsf K}$.
\item Let\/ $\hat U_0=\{\hat F\in Y:\|\hat F-\mathsf eF_0\|_{C^1}<\delta\}$. The function
$(\hat F,x,t,z,E)\mapsto h_{\hat F}(x,t,z,E)$ on\/ $\hat U_0\times W_{\mathsf K}$ is of class
$C^b$ along smooth families.
\item For every compact set\/ $\mathsf K'\subset W_{\mathsf K}$ and $j\le b-1$ there is $C$
such that\/ $\|h_{\hat F}-h_{\hat F'}\|_{C^j(\mathsf K')}\le C\,\|\hat F-\hat F'\|_{C^j}$ for
$\hat F,\hat F'\in\hat U_0$ with\/ $\|\hat F-\mathsf eF_0\|_Y,\|\hat F'-\mathsf eF_0\|_Y\le1$;
the norm on the left includes the derivatives with respect to $E$.
\item \emph{Locality.} The value $h_{\hat F}(x,t,z,E)$ depends only on the restriction of\/
$\hat F$ to the segment $\sigma(x,t,z,E)$.
\end{enumerate}
\end{lemma}

\begin{proof}
(a) The set of the level points $\ell_E(x,t,z)$, $(x,t,z,E)\in\mathsf K$, is a compact subset
of the open set\/ $\T^n\times\mathcal U^\varrho$, and $|h_{F_0}-h|\le\rho_0/2$. Hence for a
small $\eta\le\rho_0/2$ and a small neighbourhood $W_{\mathsf K}$ the segments lie in\/
$\T^n\times\mathcal U^\varrho$, where $\mathsf eF_0=F_0$, and in the set of
\eqref{eq:pb-monotone}. By \eqref{eq:pb-monotone},
$\partial_P\mathbf H_{\mathsf eF_0}\ge\nu_0$ on the segments, and
$|\partial_P(\hat F-\mathsf eF_0)^M|\le\sqrt n\,|k_n|\,\|\hat F-\mathsf eF_0\|_{C^1}$, the
norm of $C^1$ being the maximum of the partial derivatives. We take
$\delta\le\min(\nu_0/(2\sqrt n\,|k_n|),\nu_0\eta/2)$. Then $\partial_P\mathbf H_{\hat F}\ge\nu_0/2$ on
the segments, the function $P\mapsto\mathbf H_{\hat F}(x,t,z,P)-E$ is strictly increasing on
the segment, and at its ends $P=-h_{F_0}\pm\eta$ it has the signs $\pm$, because
$\mathbf H_{\mathsf eF_0}-E$ has there absolute value at least $\nu_0\eta$ and
$|\mathbf H_{\hat F}-\mathbf H_{\mathsf eF_0}|<\delta\le\nu_0\eta/2$. This gives the unique
solution. Its smoothness follows from the implicit function theorem, since the derivative
with respect to $P$ does not vanish; for $\hat F=\mathsf eF_0$ the solution is $h_{F_0}$.

(b) On the segments $\mathsf eF=F$. The function $-h_{\mathsf eF}$ is therefore a zero of
$P\mapsto\mathbf H_F(x,t,z,P)-E$ with $|h_{\mathsf eF}-h|\le|h_{\mathsf eF}-h_{F_0}|+
|h_{F_0}-h|<\eta+\rho_0/2\le\rho_0$. By \eqref{eq:pb-monotone} this function is strictly
increasing on the interval\/ $|P+h(z,E)|\le\rho_0$, and $-h_F$ is a zero of it in this
interval. Hence $h_{\mathsf eF}=h_F$.

(c) Let $\gamma:G\to\hat U_0$ be a smooth family. The function
$(e,x,t,z,E,P)\mapsto\mathbf H_{\gamma(e)}(x,t,z,P)-E$ is of class $C^b$, and its derivative
with respect to $P$ is at least $\nu_0/2$ at the points of the segments. By the implicit
function theorem its zero near a given zero is a function of class $C^b$ of
$(e,x,t,z,E)$, and by the uniqueness in (a) it is $-h_{\gamma(e)}(x,t,z,E)$.

(d) Let $\hat F_\varsigma=\hat F'+\varsigma(\hat F-\hat F')$, $0\le\varsigma\le1$. By (c),
applied to the affine family, $h_\varsigma=h_{\hat F_\varsigma}$ is of class $C^b$ in
$(\varsigma,x,t,z,E)$, and differentiating the equation of the level,
\[
 \partial_\varsigma h_\varsigma=\frac{(\hat F-\hat F')^M(x,t,z,-h_\varsigma)}
 {\partial_P\mathbf H_{\hat F_\varsigma}(x,t,z,-h_\varsigma)} .
\]
The derivatives of $h_\varsigma$ of orders at most $j$ on\/ $\mathsf K'$ are bounded by
implicit differentiation in terms of\/ $\|\mathbf H_{\hat F_\varsigma}\|_{C^{j}}$, which is
bounded since\/ $\|\hat F_\varsigma-\mathsf eF_0\|_Y\le1$, and of the lower bound $\nu_0/2$
of the denominator. By the formula for the derivatives of a composition and of a quotient,
the derivatives of the right-hand side of orders at most $j$ are bounded by
$C\|\hat F-\hat F'\|_{C^j}$, with $C$ depending on bounds for the derivatives of
$\mathbf H_{\hat F_\varsigma}$ of orders at most $j+1\le b$. Integration in $\varsigma$ gives
(d). (e) is clear from the definition.
\end{proof}

\subsection{Frames and frozen continuations}\label{ss:pb-frames}

\begin{definition}[frame]\label{def:pb-frame}
Let $M$ be an integer clock chart as in Section~\ref{ss:pb-notation}. A \emph{frame} in $M$
consists of a manifold\/ $\mathbb V$ of dimension $2m$ with a $1$-form $\vartheta$ whose
differential is symplectic, a step $d\in(0,1]$, an open set\/
$\widetilde{\mathcal V}\subset\mathbb V\times(\R/d\Z)$ and a local diffeomorphism
\[
 \Psi:\widetilde{\mathcal V}\to\T^m\times\T\times\Int\Ball_*,\qquad(v,s)\mapsto(x,t,z),
\]
of class $C^{b_\Psi}$, $b_\Psi\ge2$, such that $t\circ\Psi=\kappa s+\kappa_0$ with constants
$\kappa>0$ and $\kappa_0$, $\kappa d$ an integer, and
\begin{equation}\label{eq:pb-frame}
 \Psi^*(z\cdot dx)=c\,\vartheta-k_\Psi\,ds+\beta+dR
\end{equation}
with a constant $c\ne0$, a function $k_\Psi$, a closed $1$-form $\beta$ and a function $R$
on\/ $\widetilde{\mathcal V}$. The frame has a \emph{margin} on an open set\/
$\widetilde{\mathcal V}_0\subset\widetilde{\mathcal V}$ if the closure\/ $\mathsf K_\Psi$ of\/
$\Psi(\widetilde{\mathcal V}_0)$ is a compact subset of\/ $\T^m\times\T\times\Int\Ball_*$ and
$\ell_{E_0}(\mathsf K_\Psi)\subset\T^n\times\mathcal U^\varrho$.
\end{definition}

For a frame with a margin on\/ $\widetilde{\mathcal V}_0$ we apply
Lemma~\ref{lem:pb-level} to $\mathsf K=\mathsf K_\Psi\times[E_0-e_1,E_0+e_1]$, where $e_1>0$
is so small that the hypotheses of the lemma hold, and we obtain $W_{\mathsf K}$, $\eta$,
$\delta$, $\hat U_0$; we put $J_0=(E_0-e_1,E_0+e_1)$. For $\hat F$ as in
Lemma~\ref{lem:pb-level}(a) and $E\in J_0$ the \emph{level embedding} is
\[
 \ell_{\hat F,E}(x,t,z)=\bigl(M^{-1}(x,t),\ \textstyle\sum_{i\le m}z_ik_i
 -h_{\hat F}(x,t,z,E)\,k_n\bigr),\qquad(x,t,z)\in W_{\mathsf K,E},
\]
where $W_{\mathsf K,E}$ is the set of the points $(x,t,z)$ with $(x,t,z,E)\in W_{\mathsf K}$.
It is a diffeomorphism onto an open subset of\/ $\Lambda_{\hat F,E}$ contained in
$\Reg_{\hat F,E}$, because $\partial_P\mathbf H_{\hat F}\ne0$ on the segments, and as in the
proof of Lemma~\ref{lem:reduction}
\begin{equation}\label{eq:pb-level-form}
 \ell_{\hat F,E}^*(p\cdot d\theta)=z\cdot dx-h_{\hat F}(x,t,z,E)\,dt,\qquad
 dt(X_{\hat F})=\partial_P\mathbf H_{\hat F}>0 ,
\end{equation}
where $X_{\hat F}$ is the Hamiltonian vector field of $H+\hat F$ on the level, written in
the coordinates $(x,t,z)$.

\begin{lemma}[frozen continuation]\label{lem:pb-frame}
\begin{enumerate}[label=\textup{(\alph*)},leftmargin=*]
\item Let\/ $(\mathbb V,\vartheta,d,\Xi_0)$ be a reduced chart of\/ $\Reg_{F_0,E_0}$ with the
Hamiltonian $\mathcal K_0$, and suppose that\/ $\Xi_0=\ell_{F_0,E_0}\circ\Psi$ for a map\/
$\Psi:\widetilde{\mathcal V}\to\T^m\times\T\times\Int\Ball_*$ of class $C^{b_\Psi}$ with
$t\circ\Psi=\kappa s+\kappa_0$, $\kappa d\in\Z\setminus\{0\}$. Then $\kappa>0$, and\/ $\Psi$
is a frame with $c=c_\Xi$, $\beta=\beta_\Xi$, $R=R_\Xi$ and
\[
 k_\Psi=c\,\mathcal K_0-\kappa\,h_{F_0}(\Psi,E_0) .
\]
\item Let the frame of\/ \textup{(a)} have a margin on\/ $\widetilde{\mathcal V}_0$, and let
$\hat F$ be of class $C^q$, $q\ge2$, with\/ $\|\hat F-\mathsf eF_0\|_{C^1}<\delta$, and
$E\in J_0$. Then the \emph{frozen continuation}
$\Xi_{\hat F,E}=\ell_{\hat F,E}\circ\Psi$ on\/ $\widetilde{\mathcal V}_0$ is a reduced chart
of\/ $\Reg_{\hat F,E}$ with the same $\vartheta$, $d$, $c$, $\beta$, $R$ and the Hamiltonian
\begin{equation}\label{eq:pb-frozen-K}
 \mathcal K_{\hat F,E}=\mathcal K_0+\Delta\mathcal K_{\hat F,E},\qquad
 \Delta\mathcal K_{\hat F,E}=\frac\kappa c\,\bigl(h_{\hat F}(\Psi,E)-h_{F_0}(\Psi,E_0)\bigr).
\end{equation}
It is injective if and only if\/ $\Psi$ is injective on\/ $\widetilde{\mathcal V}_0$. If\/
$\hat F=\mathsf eF$ with $F$ in the sector, it is a reduced chart of\/ $\Reg_{F,E}$, and
$\Xi_{\mathsf eF,E}=\ell_{F,E}\circ\Psi$.
\item Let $b'=\min(b,b_\Psi)$. The function
$(\hat F,E,v,s)\mapsto\Delta\mathcal K_{\hat F,E}(v,s)$ on\/
$\hat U_0\times J_0\times\widetilde{\mathcal V}_0$ is of class $C^{b'}$ along smooth
families; hence it and its derivatives with respect to $(E,v,s)$ of orders at most $b'-k$
are $k$-regular. If the derivatives of\/ $\Psi$ of orders at most $j\le b'$ are bounded on\/
$\widetilde{\mathcal V}_0$, $j\le b-1$, then
\[
 \|\Delta\mathcal K_{\hat F,E}\|_{C^j(\widetilde{\mathcal V}_0)}
 \le C\bigl(\|\hat F-\mathsf eF_0\|_{C^j}+|E-E_0|\bigr)
\]
for $\hat F\in\hat U_0$ with\/ $\|\hat F-\mathsf eF_0\|_Y\le1$, where the norm on the left is
taken in the variables $(v,s)$.
\item \emph{Locality.} The value $\mathcal K_{\hat F,E}(v,s)$ depends on $\hat F$ only
through its restriction to the segment $\sigma(\Psi(v,s),E)$; for a set\/
$\mathsf S\subset\widetilde{\mathcal V}_0$ the restriction of\/ $\mathcal K_{\hat F,E}$ to\/
$\mathsf S$ depends only on the restriction of\/ $\hat F$ to the union of the segments over
$\Psi(\mathsf S)$, which lies in\/ $\T^n\times\mathcal U^\varrho$.
\end{enumerate}
\end{lemma}

\begin{proof}
(a) By \eqref{eq:pb-level-form} and $dt=\kappa\,ds$ on\/ $\widetilde{\mathcal V}$,
\[
 \Xi_0^*\lambda=\Psi^*(z\cdot dx)-\kappa\,h_{F_0}(\Psi,E_0)\,ds .
\]
Comparing with \eqref{eq:ring-reduced} we obtain \eqref{eq:pb-frame} with the stated $c$,
$\beta$, $R$, $k_\Psi$. Let $\mathsf Y=\Xi_0^*X$. Then $\kappa\,ds(\mathsf Y)=
d(t\circ\Xi_0)(\mathsf Y)=dt(X)>0$ by \eqref{eq:pb-level-form}, and $ds(\mathsf Y)>0$ by
\eqref{eq:ring-reduced}; hence $\kappa>0$.

(b) The image of\/ $\Psi$ on\/ $\widetilde{\mathcal V}_0$ lies in $W_{\mathsf K,E}$, so\/
$\Xi_{\hat F,E}$ is a local diffeomorphism into $\Reg_{\hat F,E}$, of class
$C^{\min(q,b_\Psi)}$.
By \eqref{eq:pb-level-form} and \eqref{eq:pb-frame},
\[
 \Xi_{\hat F,E}^*\lambda=c\,\vartheta-\bigl(k_\Psi+\kappa h_{\hat F}(\Psi,E)\bigr)\,ds
 +\beta+dR=c\,(\vartheta-\mathcal K_{\hat F,E}\,ds)+\beta+dR ,
\]
with $c\,\mathcal K_{\hat F,E}=k_\Psi+\kappa h_{\hat F}(\Psi,E)$, which is
\eqref{eq:pb-frozen-K} by (a). As in (a),
$ds(\Xi_{\hat F,E}^*X_{\hat F})=\kappa^{-1}dt(X_{\hat F})>0$. The function
$\mathcal K_{\hat F,E}$ is of class $C^2$, since\/ $\mathcal K_0$ is and $q,b_\Psi\ge2$. The
level embedding is injective, so\/ $\Xi_{\hat F,E}$ is injective exactly when\/ $\Psi$ is.
The last assertion follows from Lemma~\ref{lem:pb-level}(b) and from
$\Reg_{\mathsf eF,E}=\Reg_{F,E}$ (Section~\ref{ss:rc-real}).

(c) For a smooth family $\gamma$, the function $h_{\gamma(e)}(x,t,z,E)$ is of class $C^b$ by
Lemma~\ref{lem:pb-level}(c), and its composition with $\Psi$ is of class $C^{b'}$. The
estimate follows from Lemma~\ref{lem:pb-level}(d), applied to $\hat F$ and $\mathsf eF_0$,
from the smoothness of $h_{F_0}$ in $E$ and from the formula for the derivatives of a
composition. (d) follows from Lemma~\ref{lem:pb-level}(e) and (a).
\end{proof}

\begin{remark}[the times of the charts]\label{rem:pb-times}
The reduced charts on which the twist charts of Parts~VI and~VII are built satisfy the
hypothesis of Lemma~\ref{lem:pb-frame}(a): each lies over the domain of one clock chart, and
its time is an affine function of the angle of the clock.
\begin{enumerate}[label=\textup{(\arabic*)},leftmargin=*]
\item \emph{Node charts} (Theorem~\ref{thm:fullnode}): the chart is the composition of the
level embedding of the clock chart $M$ at the node and of the change
\eqref{eq:node-variables}, with $s=\delta t$; so $\kappa=1/\delta$, $d=\delta$, $\kappa d=1$.
The points $z=z_E+\delta(J-\delta\partial_xU_*)$ with\/ $|J|\le\rho$ lie in\/ $\Ball_*$ by the
first lines of the proof of Theorem~\ref{thm:fullnode}. In Part~VI the node charts are used
with the time multiplied by a positive constant ($1/\nu_a$ for $n=3$,
Section~\ref{ss:nodes-charts}), which multiplies $\kappa^{-1}$ and $d$ by this constant. For
$n=3$ the strip along the old saddle of a node is a twist chart on the node chart composed
with the linear map\/ $\varpi$ of Section~\ref{ss:nodes-saddle}, which is defined on a lift
of the angle $x$, does not depend on $s$, on the perturbation or on $E$, and is injective on
the set\/ $|\zeta|<3\rho_1$ \textup{(}Section~\ref{ss:nodes-strip}; $\rho_1=\frac17$ by
condition \ref{O12}\textup{)}.
\item \emph{Edge charts} (Propositions~\ref{prop:edge-field} and~\ref{prop:edges-chart}): the
level embedding of a clock chart adapted to\/ $\Pi$, the affine change
\eqref{eq:edge-variables} at a fixed time and a shift of the momenta as in
Lemma~\ref{lem:frozen}, which does not change the angles and the time; $s=d\,t$, as is
stated in the proof of Proposition~\ref{prop:edges-chart}(a). An arc of an edge is covered
by several clock charts, but every edge chart lies over one of them.
\item \emph{Free turns} (Propositions~\ref{prop:turn-first} and~\ref{prop:turn-graph}): the
level embedding of the node chart $M$, the change of Lemma~\ref{lem:homological}, which acts
at a fixed time, and \eqref{eq:turn-variables} with $s=d\,t$, on a lift of the common
angles $x$. This is the first chart of a restricted chart. Its frame\/ $\Psi_1$ is injective
on the set\/ $\mathbb D_1\times(\R/d\Z)$ of \textup{(D1)} for the first elimination, which we
take as the set\/ $\widetilde{\mathcal V}_{1,0}$ of Proposition~\ref{prop:pb-nested}: two
points of the lift with the same image are of the form $(x,Y)$ and
$(x+\mathsf m,Y+\chi'(v)^t\mathsf m)$ with the same actions, $\mathsf m\in\Z^{n-3}$, while
$|x|<3\rho_1=\frac12$ on\/ $\mathbb D_1$, because $\rho_1=\frac16$ in
Proposition~\ref{prop:turn-graph} \textup{(}condition \ref{O12}\textup{)}; so $\mathsf m=0$.
The restricted chart is used in the time $s'=\varkappa s=\Delta t$ of
\eqref{eq:turn-second}, and the twist charts of the free turns are twist charts on this
restricted chart: those of the families of the corrected model, obtained through
Proposition~\ref{prop:ring-family}, the strip of Section~\ref{ss:nodes-saddle}, and the
twist charts of the inner stations \textup{(}Section~\ref{ss:nodes-turn}\textup{)}, obtained
through Proposition~\ref{prop:ring-normal}. In the terms of
Proposition~\ref{prop:pb-nested} below, the second frame is the composition of the rescaling
\eqref{eq:turn-second} with the coordinates of Lemma~\ref{lem:ring-floquet} for the
families, with the linear map\/ $\varpi$ of Section~\ref{ss:nodes-saddle} for the strip, and
with the shift of the momenta of Lemma~\ref{lem:turn-ends}, which does not depend on the
time, followed by the affine change of Lemma~\ref{lem:edge-chart} for one strong pair, for
an inner station. These maps do not depend on $s$, on the perturbation or on $E$, and
$\kappa_2'=0$. The second frames are injective on the sets\/ $\mathbb D_2\times(\R/d_2\Z)$ of
\textup{(D1)} for the second elimination: for the families because no cycle of a family has
a negative real multiplier, so that the map\/ $\Phi$ of Lemma~\ref{lem:ring-floquet} has the
angle of period one and is injective on $\T\times\mathsf P_0\times\{|\zeta|<3\rho_1\}$
\textup{(}Proposition~\ref{prop:ring-family}, Lemma~\ref{lem:ring-floquet}(d)\textup{)}, and for the strip and the inner
stations because they are defined on a lift of one strong angle and $6\rho_1<1$
\textup{(}$\rho_1=\frac17$, condition \ref{O12}\textup{)}. Here $\kappa_2=1/\varkappa$,
$\kappa_2'=0$ and $\kappa_2d_2=d$.
\item \emph{Strips along the old walls} (Proposition~\ref{prop:senior}): the first chart is
a node chart composed with the change \eqref{eq:senior-separation}, on a lift of the angle
$x_1$; its frame is injective on\/ $\mathbb D_1\times(\R/d\Z)$, since $\rho_1\le\frac16$ in
Proposition~\ref{prop:senior} \textup{(}condition \ref{O12} and the remark after that
proposition\textup{)}. The restricted chart is used in the time multiplied by
$\sqrt{d_0\eta}$ \textup{(}\eqref{eq:second-scaling}\textup{)}, and the twist chart on it is
the strip of Section~\ref{ss:nodes-saddle}; its second frame is the rescaling
\eqref{eq:second-scaling} composed with the projection\/ $\varpi$ of the lifted angles
$z_\perp$ to their torus, which is injective on\/ $|\zeta|<3\rho_1$ because $\rho_1=\frac17$.
These maps do not depend on $s$, on the perturbation or on $E$, and $\kappa_2'=0$; here
$\kappa_2=1/\sqrt{d_0\eta}$ and $\kappa_2d_2=d$.
\item \emph{Fold charts} (Lemma~\ref{lem:fc-average}(b), Proposition~\ref{prop:fc-chart},
Lemma~\ref{lem:fc-torus}): $\Xi=\Xi_0\circ\Phi\circ W^{-1}$, where $\Xi_0$ is the level
embedding of the clock chart $M$ of Section~\ref{ss:fc-setting}, $\Phi$ acts at fixed $(t,E)$
and $W$ is applied at fixed $t=s/d$; so $\kappa=1/d$. On the torus of the angles
$\Xi^\circ=\Xi_0\circ\Phi$, with the same time. On the lifted space the frame is injective
on the part where $|x|<\frac12$, which contains the closure of the set where
$|\zeta|\le\rho$, since $\rho\le\rho_1\le\frac13$; this is the injectivity which is used for
the fold charts \textup{(}Proposition~\ref{prop:pb-twist}(a), Section~\ref{ss:pb-capture}\textup{)}.
\item \emph{Families} (Proposition~\ref{prop:ring-family}): the chart is $\Xi\circ(\Phi\times
\id)$ with the map\/ $\Phi$ of Lemma~\ref{lem:ring-floquet}, which acts on the space
variables only; it has the time of\/ $\Xi$. The map\/ $\Phi$ depends only on the model and
on the family, not on the perturbation, so it is frozen together with the frame. Since no
cycle of the family has a negative real multiplier, $\Phi$ has the angle $Y$ of period one
and is injective on $\T\times\mathsf P_0\times\{|\zeta|<3\rho_1\}$
\textup{(}Proposition~\ref{prop:ring-family}, Lemma~\ref{lem:ring-floquet}(d)\textup{)}; so the frame
$\Psi\circ(\Phi\times\id)$ is injective on the set\/ $\mathbb D\times(\R/d\Z)$ of
\textup{(D1)} wherever\/ $\Psi$ is injective. The reduced charts of the models in Part~VI
are node charts or restricted charts of the kinds \textup{(1)}, \textup{(3)}, \textup{(4)}
(Section~\ref{ss:nodes-charts}), and they are injective \textup{(}for a restricted chart,
the map\/ $\Xi_1\circ\imath_1$ is an injective immersion, Section~\ref{ss:ring-restricted}\textup{)}.
\end{enumerate}
What is used below is the chart at the centre, that is, the coordinate change for the
perturbation $F_0$ and the energy $E_0$. In all the cases above this change depends on $E$
(through the centre $z_E$ of the node, the point $p_b$ of the edge on the level $E$, or the
energy in Lemma~\ref{lem:fc-average}); the frame keeps the change of the energy $E_0$, and
the energy enters the frozen chart only through the level function. The difficulty of
Remark~\ref{rem:frozen-centre} does not arise, because $E$ varies in a neighbourhood of
$E_0$ which may depend on the centre. The class $b_\Psi$ of a frame is the class of the
coordinate change of the chart at the centre; it is finite in general (for instance $r+6$ for
the fold charts, Lemma~\ref{lem:fc-average}(b)). The lower bounds for it which are needed
below are stated in Definition~\ref{def:pb-datum} \textup{(}class $C^{r+6}$ on the set\/
$\mathbb D\times(\R/d\Z)$ and $C^{r+2}$ on the margin set, together with the class $C^{r+2}$
of the Hamiltonian of the chart there\textup{)}, in Corollary~\ref{cor:pb-chart-probe}
\textup{(}$b_\Psi\ge b+2$\textup{)} and in the hypothesis \ref{pb-H} of
Lemma~\ref{lem:pb-normal}; they hold by Remark~\ref{rem:pb-classes}.
\end{remark}

\subsection{Parameters in the elimination of hyperbolic pairs}\label{ss:pb-param}
We use the notation of Section~\ref{sec:nhim}. In the proof of Theorem~\ref{thm:hyp} the
graph is obtained from a system \eqref{eq:hyp-cut} in which the size of the perturbation is
a central variable $e$. For a family of Hamiltonians it is convenient to fix $e$.

\begin{lemma}[the cut-off system]\label{lem:pb-cut}
Let\/ $\mathcal H=\mathsf h(J)+N(s,w,\zeta)+G(s,w,\zeta)$ satisfy the hypotheses of
Theorem~\textup{\ref{thm:hyp}}, with $N$ as in Remark~\textup{\ref{rem:hyp}\ref{rem:hyp-N}},
$\epsilon_1\le\epsilon_1^0$ and $\epsilon_2\le\epsilon_2^0$, and let $k=r+3$, $M$, $\mu$,
$M_1$, $\rho$, $\varphi$ be the numbers and the function of the proof of the theorem. Let
\begin{equation}\label{eq:pb-cut}
 \dot w=\mathsf V(J)+\varphi(|\zeta|/\rho)\,F(s,w,\zeta),\qquad
 \dot\zeta=L_0\zeta+\varphi(|\zeta|/\rho)\,B(s,w,\zeta),
\end{equation}
where $F$ and $B$ are the functions of Step~\textup{1} of that proof, defined by means of
$G$ itself. This is the \emph{cut-off system} of\/ $\mathcal H$.
\begin{enumerate}[label=\textup{(\alph*)},leftmargin=*]
\item With\/ $\mathsf E_c=\R^q\times\R^q$, the norm $\max(|Y|,M_1|J|)$ and the norms of\/
$\mathsf E_\pm$ of Step~\textup{2}, the system \eqref{eq:pb-cut} satisfies
\ref{N1}--\ref{N3} with the numbers $k$, $M$, $\mu$ of Step~\textup{2}, with
$\epsilon\le\epsilon_0$, with $\varrho\le C'\epsilon_2$ and with the constants $C_j$ of
Step~\textup{2}.
\item Its invariant graph \textup{(}Theorem~\textup{\ref{thm:graph})} is the graph\/
$\mathsf Z$ of Theorem~\textup{\ref{thm:hyp}(a)}, and its strong fibres
\textup{(}Theorem~\textup{\ref{thm:fibres})} are the fibres of
Remark~\textup{\ref{rem:hyp}(1)}.
\item It coincides with the Hamiltonian system of\/ $\mathcal H$ on the set\/
$|\zeta|\le\rho$, and its right-hand side at a point with\/ $|\zeta|<2\rho$ depends only on
the derivatives of\/ $N$ and $G$ of the first order at this point; for\/ $|\zeta|\ge2\rho$
it is $(\mathsf V(J),L_0\zeta)$.
\end{enumerate}
\end{lemma}

\begin{proof}
If $\epsilon_2=0$, then $G=0$ and \eqref{eq:pb-cut} is \eqref{eq:hyp-cut} with $e=0$. If
$\epsilon_2>0$, then $G=\epsilon_2\widehat G$ and \eqref{eq:pb-cut} is the restriction of
\eqref{eq:hyp-cut} to the invariant hyperplane $e=e_*=\epsilon_2/\epsilon_2^0\le1$, since
$G_{e_*}=\epsilon_2^0e_*\widehat G=G$. (a) The function $R$ of \eqref{eq:pb-cut} is the
restriction of the function $R$ of \eqref{eq:hyp-cut} to this hyperplane. The norm of\/
$\mathsf E_c$ in Step~2 is the maximum of the norms of the components, so the norm of the
derivative of the restriction with respect to $(Y,J,\zeta)$ is at most the norm of the full
derivative, which is at most $\epsilon_0$ by the choices of Step~2; the same holds for the
higher derivatives. The bound for $R_\pm(s,c,0)$, a component of
$\mathbb J\partial_\zeta G(s,w,0)$, is $C'\epsilon_2$. (b) A solution of \eqref{eq:pb-cut}
with $c(t_0)=c_0$ and $\sup_te^{-\mu_0|t-t_0|}|y(t)|<\infty$, completed by $e\equiv e_*$, is
a solution of \eqref{eq:hyp-cut} with the same property. By the uniqueness in
Theorem~\ref{thm:graph}(a) for \eqref{eq:hyp-cut}, the graph of \eqref{eq:pb-cut} is
$Z(\cdot,\cdot,e_*)=\mathsf Z$. In the same way the uniqueness in
Theorem~\ref{thm:fibres}(a) identifies the fibres. (c) follows from $\varphi=1$ on $[0,1]$,
$\varphi=0$ on $[2,\infty)$ and from the definitions of $F$ and $B$.
\end{proof}

The frozen charts are constructed with the cut-off system of the centre, but they are
controlled only in a lower order. The proof of Theorem~\ref{thm:hyp} chooses, for given data
$q$, $q'$, $r_c$, $C_0$, $\rho_1$, $L_0$, the norms of Step~2, the numbers $M$, $\mu$, which depend only
on $L_0$, the numbers $M_1$, $\epsilon_1^0$, $\rho$, $\epsilon_2^0$, and the function
$\varphi$; we call them the numbers of the \emph{construction for the order $r_c$}. Here
$\epsilon_2^0$ is the threshold of the statement of the theorem: it includes the smallness
condition which the proof imposes on it for the nondegeneracy of the forms of Step~4
\textup{(}condition \ref{pb-ND} below\textup{)}. For the
numbers \eqref{eq:nh-alpha} we write
\[
 \epsilon_0(k)=\frac{\mu}{16(k+3)M},\qquad\mu_0(k)=\frac{\mu}{4(k+3)} ;
\]
both decrease in $k$. We say that $\mathcal H=\mathsf h(J)+N(s,w,\zeta)+G(s,w,\zeta)$
satisfies \ref{P1}--\ref{P3} \emph{with the order $r$} if it satisfies them with $r$ in place
of the order of Theorem~\ref{thm:hyp} \textup{(}derivatives of orders at most $r+6$\textup{)},
with $N$ as in Remark~\ref{rem:hyp}\ref{rem:hyp-N}; then
$\epsilon_2=\sup_s\|G(s,\cdot)\|_{C^{r+6}}$. We write $\mathfrak a=J\cdot dY$ and
$\mathfrak p_w=P\cdot d_wx$ as in Step~4, with $(x,P)$ the components of the graph, and we
consider the condition
\begin{enumerate}[label=\textup{(ND)},leftmargin=*]
\item\label{pb-ND} the forms $d_w\mathfrak a+\tau\,d_w\mathfrak p_w$, $0\le\tau\le1$, are
nondegenerate on the slices $\{s=\mathrm{const}\}$, and the norms of the inverses of their
matrices are bounded by a number $C_{\rm ND}$, uniformly in $(s,w,\tau)$.
\end{enumerate}
The proof of Theorem~\ref{thm:hyp} states that \ref{pb-ND} holds when $\mathcal H$ satisfies
its hypotheses (Step~4, where the fields $\mathsf X_\tau$ are defined; the threshold
$\epsilon_2^0$ of the theorem includes the smallness required there); this
is the uniform nondegeneracy which is used there, and we use it in this form.

\begin{lemma}[reduced orders]\label{lem:pb-reduced}
Let the numbers of the construction for an order $r_c\ge1$ be fixed, let $1\le r\le r_c$, and
let\/ $\mathcal H$ satisfy \ref{P1}--\ref{P3} with the order $r$, with the constant $C_0$,
with $\epsilon_1\le\epsilon_1^0$ and $\epsilon_2\le\epsilon_2^0$. Let \eqref{eq:pb-cut} be
its cut-off system, formed with the number $\rho$ and the function $\varphi$ of the
construction for $r_c$.
\begin{enumerate}[label=\textup{(\alph*)},leftmargin=*]
\item The cut-off system satisfies \ref{N1}--\ref{N3} with $k=r+3$, the numbers $M,\mu$, a
number $\epsilon\le\epsilon_0(r_c+3)\le\epsilon_0(r+3)$, a number $\varrho$ with
$2M\varrho/\mu\le\rho/2$, and constants $C_j$, $2\le j\le r+5$, which depend only on the data
and on $r$; $C_2$ does not depend on $r$. Consequently the assertions of
Theorem~\textup{\ref{thm:hyp}(a)} hold for\/ $\mathcal H$, with its graph\/ $\mathsf Z$ of
class $C^{r+2}$ in $w$, $|\mathsf Z|\le\rho/2$, and with \eqref{eq:hyp-Z} for a constant
which depends only on the data and on $r$.
\item Theorem~\textup{\ref{thm:fibres}} applies with $k=r+3$. The fibres satisfy
$|u(t)-V(t)|\le2M|\xi|e^{-\mu_1|t-t_0|}$, the bounds for the components and for their
derivatives in $\xi$ of Theorem~\textup{\ref{thm:fibres}(b)}, and the bounds of
Theorem~\textup{\ref{thm:fibres}(b)} for the first derivatives with respect to $(c_0,\xi)$
with constants which depend only on $M$, $\mu$, $C_2$ and a bound for\/ $|\xi|$, not on $k$;
the exponents satisfy $\mu_1-\mu_0(r+3)\ge\frac34\mu_1$ and $\mu_0(r+3)\le\frac18\mu_1$. The
fibres are of class $C^{r+3}$ in $(c_0,\xi)$ and of class $C^1$ in all the variables, and
Theorem~\textup{\ref{thm:fibres}(c)} holds.
\item If\/ $\mathcal H$ satisfies \ref{pb-ND}, then Steps~\textup{3--5} of the proof of
Theorem~\textup{\ref{thm:hyp}} apply, and Theorem~\textup{\ref{thm:hyp}(b)} holds with the
canonization of class $C^{r+1}$ and with constants depending only on the data, on $r$ and on
$C_{\rm ND}$.
\item Let\/ $\mathcal H'$ satisfy the same hypotheses, with the same\/ $\mathsf h$ and $N$, and
let $\delta=\sup_s\|G(s,\cdot)-G'(s,\cdot)\|_{C^2}$. Then
$\sup|\mathsf Z-\mathsf Z'|+\sup|D_w\mathsf Z-D_w\mathsf Z'|\le C\delta$, with $C$ depending
only on the data and on $r$. If\/ $\mathcal H$ satisfies \ref{pb-ND} and $\delta$ is small
enough, then $\mathcal H'$ satisfies \ref{pb-ND} with $2C_{\rm ND}$, and the canonizations
satisfy $\sup|\Psi_s-\Psi'_s|\le C'\delta$.
\item If\/ $\mathcal H$ satisfies the hypotheses of Theorem~\textup{\ref{thm:hyp}} with the
order $r_c$, then its graph, its fibres, its canonization, its restricted Hamiltonian and the
function\/ $\mathfrak G$ obtained in \textup{(a)}--\textup{(c)} for the order $r$ are those
of Theorem~\textup{\ref{thm:hyp}} and Remark~\textup{\ref{rem:hyp}(1)} for the order $r_c$.
\item \emph{Twist charts.} Let\/ $\mathcal K_0=\mathsf h_0+N+G_0$ satisfy the hypotheses of
Proposition~\textup{\ref{prop:ring-normal}} with the order $r_c$ and with $\epsilon_2<\xi_0$,
and let\/ $\mathsf T_0$ be the twist chart obtained there. There is $\delta_0>0$ such that for
every\/ $\mathcal K=\mathsf h_0+N+G$ on the same reduced chart, with
$\sup_s\|G-G_0\|_{C^{r+6}}<\delta_0$, the construction of the proof of
Proposition~\textup{\ref{prop:ring-normal}} with the extension, the cut-off functions, the
numbers $\rho$, $\mu_f=\mu/2$, $r_f$ and the tube formula of\/ $\mathsf T_0$ gives objects
which satisfy all the requirements of a twist chart of class $C^{r+1}$, except possibly the
injectivity of\/ $\Xi\circ\imath$, with the same $\mathsf P$, $\sigma$, $\mathsf h$,
$\mathsf t_\pm$, $\mu_f$, $r_f$, and with \ref{T4r} in the following form: the hypothesis\/
$|\xi_0|<r_f/C_f$ and the estimate $|\xi(s)|\le C_f|\xi_0|e^{-\mu_f(s-s_0)}$ hold with the
constant $C_f$ of\/ $\mathsf T_0$, the bounds for the derivatives hold with a constant
$C_f'\ge C_f$ depending only on the data, on $r$ and on\/ $\mathsf T_0$, and the converse part
holds as stated. The same holds for Lemma~\textup{\ref{lem:fc-normal}} at a fixed energy
\textup{(}fold charts\textup{)}, for Proposition~\textup{\ref{prop:ring-family}} \textup{(}in
the coordinates of Lemma~\textup{\ref{lem:ring-floquet}}, in which the angle has the period
one, because no cycle of the family has a negative real multiplier\textup{)}, and, with
\textup{(a)}--\textup{(e)}
in place of the twist chart, for the first eliminations of
Propositions~\textup{\ref{prop:turn-graph}} and~\textup{\ref{prop:senior}}.
\end{enumerate}
\end{lemma}

In \textup{(f)} the numbers $C_f$ and $r_f$ of\/ $\mathsf T_0$ are understood as follows
\textup{(}condition \ref{O13}\textup{)}: $C_f$ is at least the constant of the estimate of
Theorem~\ref{thm:fibres}\,(a) for the cut-off system, written for the fibre coordinate in a
fixed basis, which depends only on $M$ and on the norms of Step~2; and $r_f$ is so small
that for every system which satisfies \ref{N1}--\ref{N3} with the numbers of the
construction the fibres with\/ $|\xi|<r_f$ over the bases with $J\in\mathsf P_1$ lie in the
set\/ $|\zeta|<\rho$, $J\in\mathsf P_1'$. The proof of Proposition~\ref{prop:ring-normal}
allows this choice, since \ref{T4r} remains true when $C_f$ is increased and $r_f$ is
decreased. We also use that the constant in the estimate of the product with a cut-off
function in the norm of $C^{r+6}$ is at most the constant for $C^{r_c+6}$, the norms being
the maxima of the partial derivatives.

The numbers which are kept are the thresholds and radii $\epsilon_1^0$, $\epsilon_2^0$,
$\xi_0$, $\rho$, $M_1$, $r_f$, the exponent $\mu_f$ and the constant $C_f$ of the first part
of \ref{T4r}; the constants $C$ of the quantitative bounds \textup{(}such as \eqref{eq:hyp-Z},
the bounds for $G_2$, $\Psi_s-\id$, $g$, $\imath$\textup{)} and the constant of the derivative
bounds of \ref{T4r} may have to be enlarged. The only step of the proof of
Theorem~\ref{thm:hyp} which does not follow from the choices for the order $r_c$ by a
monotonicity argument is the nondegeneracy \ref{pb-ND}: the part of the threshold
$\epsilon_2^0$ which ensures it in Step~4 refers to the Hamiltonians which satisfy the
hypotheses of the theorem with the order $r_c$, while the frozen Hamiltonians are controlled
only in the lower order $r$. This is
why \ref{pb-ND} is a hypothesis in \textup{(c)}, verified in \textup{(d)}--\textup{(f)} by
continuity from a Hamiltonian of the order $r_c$; this is all that the frozen charts need.

\begin{proof}
(a) If $\epsilon_2>0$ we form the system \eqref{eq:hyp-cut} with $\widehat G=G/\epsilon_2$,
so that $\|\widehat G\|_{C^{r+6}}\le1$. The estimate of\/ $\|D_uR\|$ in Step~2 of the proof
of Theorem~\ref{thm:hyp} uses only the bounds $C_0$ for the derivatives of orders two and
three of\/ $\mathsf h$ and $N$, the bound $\epsilon_1$, and bounds for the derivatives of
$\widehat G$ of orders at most two, which are at most one for both orders, since $r+6\ge3$.
Hence the right-hand side of the display of Step~2 is the same number as for the order $r_c$,
which is at most $\epsilon_0(r_c+3)\le\epsilon_0(r+3)$ by the choices for $r_c$. The function
$R_\pm(s,c,0)$ is a component of\/ $\mathbb J\partial_\zeta G_e(s,w,0)$, so
$\varrho\le C'\epsilon_2^0$ with the same $C'$, and the inequality $2MC'\epsilon_2^0/\mu\le
\rho/2$ imposed for $r_c$ does not involve the order. The derivatives of $R$ of orders $j\le
r+5$ are bounded in terms of $C_0$, of the derivatives of $\widehat G$ of orders at most
$j+1\le r+6$, of $\varphi$, $\rho$ and $M_1$; for $j=2$ only derivatives of orders at most
three enter. So \ref{N1}--\ref{N3} hold for \eqref{eq:hyp-cut} with $k=r+3$, and for its
restriction \eqref{eq:pb-cut} to a hyperplane $e=\mathrm{const}$ as in the proof of
Lemma~\ref{lem:pb-cut}. Steps~2 and~3 of the proof of Theorem~\ref{thm:hyp} now apply with
$r$ in place of $r_c$: Theorem~\ref{thm:graph} with $k=r+3$ and
Remark~\ref{rem:graph-parameters} give $Z$ of class $C^{r+3}$ in $(Y,J,e)$ with bounds
depending on $C_2,\dots,C_{r+5}$, $Z(\cdot,\cdot,0)=0$, hence\/
$\|Z(s,\cdot,e)\|_{C^{r+2}}\le C|e|$; the function\/ $\mathsf Z=Z(\cdot,\cdot,
\epsilon_2/\epsilon_2^0)$ is the graph of \eqref{eq:pb-cut} by Lemma~\ref{lem:pb-cut}(b), and
the rest of Steps~2--3 is unchanged.

(b) Theorem~\ref{thm:fibres} requires \ref{N1}--\ref{N3} with $\epsilon\le\epsilon_0(k)$,
which holds for $k=r+3$. In the proof of its part (a) the contraction in\/ $\mathfrak Y_\rho$,
$\mu/4\le\rho\le3\mu/4$, uses $4M\epsilon/\mu\le\frac14$, which holds because
$\epsilon_0(k)\le\mu/(64M)$ for every $k$; the bound $2M|\xi|e^{-\mu_1|t-t_0|}$ and the bounds
for the components in part (b) involve only $M$, $\mu$ and $\epsilon$. For the first
derivatives, the derivative of $\eta=u-V$ with respect to $(c_0,\xi)$ is the fixed point in
$\mathfrak Y_{\mu_1-\mu_0}$ of a linear equation whose operator has the norm at most
$(4M/\mu)\epsilon\le\frac14$ there, because $\mu_1-\mu_0\in[\mu/4,3\mu/4]$, and whose
inhomogeneous term consists of $e^{(t-t_0)L_\mp}$ applied to the direction of $\xi$, of norm
at most $M$, and of $(D_uR(t,V+\eta)-D_uR(t,V))\,\partial V$, bounded by
$C_2\,2M|\xi|e^{-\mu_1|t-t_0|}\cdot\frac43e^{\mu_0|t-t_0|}$, since the derivative $\partial V$
of the solution on the graph has the norm at most $\frac43$ in\/ $\mathfrak X_{\mu_0}$ (proof
of Theorem~\ref{thm:graph}). Its norm is therefore bounded by
$\frac43(M+\frac{4M}\mu C_2\frac{8M}3|\xi|)$, which does not depend on $k$. Finally
$\mu_0(r+3)=\mu/(4(r+6))\le\mu/28$, which gives the inequalities for the exponents. The
assertions on the classes and part (c) are those of Theorem~\ref{thm:fibres}.

(c) Under \ref{pb-ND} the field\/ $\mathsf X_\tau$ of \eqref{eq:hyp-U} is defined, and by (a)
it is of class $C^{r+1}$ in $w$ with bounded derivatives, continuously differentiable in $s$
by \eqref{eq:hyp-invariance}; its flow exists for $0\le\tau\le1$, since the field is bounded
and Lipschitz. The computations of Steps~4 and~5 are identities which do not depend on the
order, and the estimates of these steps follow from \eqref{eq:hyp-Z} with the constant of (a)
and from $C_{\rm ND}$.

(d) The right-hand sides $R,R'$ of the two cut-off systems differ by $\varphi(|\zeta|/\rho)$
times the first derivatives of $G-G'$, so\/ $|R-R'|+\|D_u(R-R')\|\le C\delta$. For an initial
point $(t_0,c_0)$ let $u,u'$ be the solutions of Theorem~\ref{thm:graph}(a). Subtracting the
equations \eqref{eq:LP} we get\/ $\|u-u'\|_{\mu_0}\le\frac43\|\mathcal K\|\sup|R-R'|\le
C\delta$.
The difference $w$ of the derivatives $u^{(1)},u'^{(1)}$ satisfies
$w=\mathcal K[D_uR(\cdot,u)w+(D_uR(\cdot,u)-D_uR'(\cdot,u'))u'^{(1)}]$, and
$|D_uR(\tau,u)-D_uR'(\tau,u')|\le C\delta+C_2|u-u'|\le C\delta e^{\mu_0|\tau-t_0|}$; since
$u'^{(1)}\in\mathfrak X_{\mu_0}$ and $\mathcal K[D_uR\,\cdot\,]$ is a contraction of\/
$\mathfrak X_{2\mu_0}$, $\|w\|_{2\mu_0}\le C\delta$. Evaluating at $t_0$ we obtain the bounds
for $\mathsf Z-\mathsf Z'$ and $D_w(\mathsf Z-\mathsf Z')$ at $(t_0,c_0)$, uniformly. The
coefficients of $d_w\mathfrak p_w$ are products of two first derivatives of the components of
the graph, which are bounded by (a); so the matrices of the forms of \ref{pb-ND} for
$\mathcal H$ and $\mathcal H'$ differ by at most $C\delta$, and \ref{pb-ND} with $2C_{\rm ND}$
follows for small $\delta$. Then the fields\/ $\mathsf X_\tau$, $\mathsf X'_\tau$ differ by at
most $C\delta$ and are Lipschitz with a common constant, and Gronwall's inequality gives the
bound for the canonizations.

(e) $\mathcal H$ satisfies the hypotheses with the order $r$, and the cut-off systems for the
two orders coincide, since they are formed with the same $\rho$, $\varphi$ and $G$. The
solution of Theorem~\ref{thm:graph}(a) for $k=r_c+3$ has the growth $\mu_0(r_c+3)\le
\mu_0(r+3)$, so it is the unique solution in the larger class of the order $r$; hence the
graphs coincide. The fibres are characterized in Theorem~\ref{thm:fibres}(a) by the rate
$\mu_1$, which does not depend on $k$. The canonization, $\mathfrak G$ and the restricted
Hamiltonian are obtained from the graph by the construction of Step~4, which does not
involve the order.

(f) Let $\delta_0$ be so small that $\sup_s\|G\|_{C^{r+6}}<\xi_0$ and, by (d) and (e), the
extended Hamiltonian satisfies \ref{pb-ND}, its canonization is uniformly within a given
distance of that of\/ $\mathsf T_0$, and its graph within a given distance in $C^1$. We go
through the proof of Proposition~\ref{prop:ring-normal}. The extension is linear in $G$ and is
the same as for $\mathsf T_0$; \ref{P1}, \ref{P2} hold with the order $r$ because they hold
with the order $r_c$, and \ref{P3} holds with $\epsilon_2\le\epsilon_2^0$ by the choice of
$\xi_0$ for the order $r_c$, since the norm of $C^{r+6}$ is at most that of $C^{r_c+6}$ and the
extension multiplies $G$ by the cut-off function. \ref{T1r} is \eqref{eq:hyp-form}, given by
(c), and the derivatives of $g$ of orders at most $r+1$ are continuous in $(s,a,p)$ as in
that proof. \ref{T2r} and \ref{T3r} follow, as there, from the coincidence of the extended
system with the system of the chart on the set where $J\in\mathsf P_1'$ and $|\zeta|<\rho$.
For \ref{T4r} we use the fibres of (b), restricted to the bases with $\sigma p\in\mathsf P_1$
and to $|\xi|<r_f$. The condition on $r_f$ in that proof is that the fibres and the solutions
of the first part of \ref{T4r} stay in the set where $J\in\mathsf P_1'$ and $|\zeta|<\rho$;
it follows from the bound $|u-V|\le2M|\xi|$, from $|\mathsf Z|\le\rho/2$, which do not depend
on the order, and from the fact that the bases over\/ $\mathsf P_1$ lie in the set where
$J$ is at a given positive distance from the complement of\/ $\mathsf P_1'$, which holds
for $\mathsf T_0$ with a margin and persists for small $\delta_0$ by (d). The estimate of
$|\xi(s)|$ is obtained from the bound of (b) for $|u-V|$, which is the same as for
$\mathsf T_0$; so the constant $C_f$ obtained in this way in the proof of
Proposition~\ref{prop:ring-normal} serves. The bounds for the derivatives follow from (b),
whose constants do not depend on the order, and from bounds for the first derivatives of\/
$\Psi_s$ and\/ $\Psi_s^{-1}$, which are uniform for small $\delta_0$ by (a) and (c); this
gives a constant $C_f'$. The exponents are those of (b). The converse part is
Theorem~\ref{thm:fibres}(c). For a fold chart the proof of Lemma~\ref{lem:fc-normal} at a
fixed energy is that of Proposition~\ref{prop:ring-normal} without the lower bound for the
twist, and the same argument applies. For Proposition~\ref{prop:ring-family} the argument is
applied in the coordinates of Lemma~\ref{lem:ring-floquet}, which do not depend on $G$; in
them the twist chart is obtained by Proposition~\ref{prop:ring-normal} on the reduced chart
$\Xi\circ(\Phi\times\id)$, whose angle has the period one, and its objects are transported
by $\Phi\times\id$. The
first eliminations of Propositions~\ref{prop:turn-graph} and~\ref{prop:senior} are
applications of Theorem~\ref{thm:hyp} to an extended Hamiltonian in which only the remainder
depends on the perturbation, and (a)--(e) apply.
\end{proof}

\begin{lemma}[dependence on parameters]\label{lem:pb-param}
\begin{enumerate}[label=\textup{(\alph*)},leftmargin=*]
\item Let\/ $\Lambda\subset\R^p$ be open and let $R:\R\times\mathsf E\times\Lambda\to\mathsf E$
be such that for every $\lambda\in\Lambda$ the system \eqref{eq:nh-system} with
$R(\cdot,\cdot,\lambda)$ satisfies \ref{N1}--\ref{N3} with the same operators $L_\pm$ and the
same constants $k$, $M$, $\mu$, $\epsilon\le\epsilon_0$, $\varrho$, $C_j$. Suppose that $R$
is of class $C^{k+2}$ on\/ $\R\times\mathsf E\times\Lambda$ and that its partial derivatives of
orders $1,\dots,k+2$ are bounded there. Let $Z(t,c,\lambda)$, $\mathsf W^s(t_0,c_0;\xi;
\lambda)$, $\mathsf W^u(t_0,c_0;\xi;\lambda)$ be the graph and the fibres of
Theorems~\textup{\ref{thm:graph}} and~\textup{\ref{thm:fibres}} for $R(\cdot,\cdot,\lambda)$.
Then $Z$ is of class $C^k$ on\/ $\R\times\mathsf E_c\times\Lambda$, and\/ $\mathsf W^s$,
$\mathsf W^u$ are of class $C^k$ in all their arguments.
\item Let\/ $\mathcal H_\lambda=\mathsf h(J)+N(s,w,\zeta)+G(s,w,\zeta,\lambda)$,
$\lambda\in\Lambda$, satisfy \ref{P1}--\ref{P3} with an order $r\le r_c$ and
\ref{pb-ND} with a constant $C_{\rm ND}$ independent of $\lambda$, with $N$ as in
Remark~\textup{\ref{rem:hyp}\ref{rem:hyp-N}}, with the same $C_0,\rho_1,L_0$ and
$\epsilon_1\le\epsilon_1^0$, $\epsilon_2\le\epsilon_2^0$ for every $\lambda$, the objects being
formed with the numbers of the construction for the order $r_c$
\textup{(}Lemma~\textup{\ref{lem:pb-reduced})}. Suppose that $N$
and $G$ are of class $C^{r+6}$ in all their variables, with bounded derivatives of orders at
most $r+6$. Then the graph\/ $\mathsf Z$ and the fibres of
Lemma~\textup{\ref{lem:pb-reduced}} are of class $C^{r+3}$ in all the variables and $\lambda$,
and the canonization $\Psi_s(\hat w)$, its inverse, the parametrization\/ $\imath$, the
function\/ $\mathfrak G$ and the difference $\widehat{\mathcal H}-\mathsf h$ are of class
$C^{r+2}$ in $(s,\hat w,\lambda)$.
\end{enumerate}
\end{lemma}

The derivatives with respect to the parameters need not be small: in contrast with
Remark~\ref{rem:graph-parameters}(2), the parameters are not added to the central
variables. Applied with the time shift as a parameter, the lemma gives the smoothness in the
time, which in Theorems~\ref{thm:graph} and~\ref{thm:fibres} is only of the first order;
this uses the smoothness of $R$ in $t$, which holds for the frozen charts.

\begin{proof}
(a) \emph{Step 1: a fixed initial time.} Fix $t_0$, put $A=\mathsf E_c\times\Lambda$ with the
norm $|a|=\max(|c_0|,|\lambda|)$ for $a=(c_0,\lambda)$, and let $u(\cdot\,;a)$ be the
solution of Theorem~\ref{thm:graph}(a) for $R(\cdot,\cdot,\lambda)$ with $c(t_0)=c_0$. In
the notation of the proof of Theorem~\ref{thm:graph} it is the fixed point of
$\mathcal T_a(u)=(c_0,0,0)+\mathcal K[R(\cdot,u(\cdot),\lambda)]$, a contraction with the
constant $\frac14$ of every space $\mathfrak X_\rho$, $\mu_0\le\rho\le(k+3)\mu_0$. Let $L$ be a
bound for $\partial_\lambda R$. Since
$\|\mathcal T_a(u)-\mathcal T_{a'}(u)\|_{\mu_0}\le|c_0-c_0'|+\|\mathcal K\|\,L\,|\lambda-
\lambda'|$ and $\|\mathcal K\|\le1/(4\epsilon_0)$ by \eqref{eq:K-norm},
\begin{equation}\label{eq:pb-lip}
 \|u(\cdot\,;a)-u(\cdot\,;a')\|_{\mu_0}\le\tfrac43\bigl(1+L/(4\epsilon_0)\bigr)|a-a'| .
\end{equation}
We now follow the proof of Theorem~\ref{thm:graph}(c) with $c_0$ replaced by $a$. For
$1\le j\le k$ let $u^{(j)}(\cdot\,;a)$, with values in the symmetric $j$-linear maps
$(\mathsf E_c\times\R^p)^j\to\mathsf E$, be the solution of \eqref{eq:LP-j} in which now
$\mathbf 1_1(\gamma,l)=(\gamma,0,0)$ for $(\gamma,l)\in\mathsf E_c\times\R^p$,
$S_1=\partial_\lambda R(\cdot,u,\lambda)\,l$, and for $j\ge2$ the function $S_j$ is the sum of
the terms
\[
 D^i_uD^\alpha_\lambda R(\cdot,u,\lambda)\bigl[u^{(j_1)},\dots,u^{(j_i)},l,\dots,l\bigr],
 \qquad i+|\alpha|\ge2,\quad j_1+\dots+j_i+|\alpha|=j ,
\]
\textup{(}suitably symmetrized\textup{)} which occur in the $j$-th derivative of the
composition
\[
 a\mapsto R\bigl(\tau,u(\tau;a),\lambda\bigr) .
\]
The factors $l$ have the weight zero and
the derivatives of $R$ are bounded, so by induction $S_j\in\mathfrak X_{j\mu_0}$, with a norm
bounded in terms of $k,M,\mu,L$ and the bounds of the derivatives of $R$, and \eqref{eq:LP-j}
has a unique solution $u^{(j)}\in\mathfrak X_{j\mu_0}$, because $\mathcal K[D_uR\,\cdot\,]$ has
the norm at most $\frac14$ there. That $u^{(j)}$ is the derivative of $u^{(j-1)}$ is proved
as in Theorem~\ref{thm:graph}: the difference
$w_h=u^{(j-1)}(\cdot\,;a+h)-u^{(j-1)}(\cdot\,;a)-u^{(j)}(\cdot\,;a)h$ satisfies a linear
equation of the form \eqref{eq:LP-j} whose inhomogeneous term is a sum of products in which
one factor is a remainder of the first order Taylor formula of a function
$D^i_uD^\alpha_\lambda R(\cdot,u,\lambda)$ with $i+|\alpha|\le j$, in the variables
$(u,\lambda)$, or of a function $u^{(j')}$ with $j'<j$. By the bounds for the derivatives of
$R$ of orders at most $j+1\le k+1$, by \eqref{eq:pb-lip} and by the induction hypothesis this
term is $O(|h|^2)$ in $\mathfrak X_{(j+1)\mu_0}$; hence $\|w_h\|_{(j+1)\mu_0}=O(|h|^2)$. The
same argument applied to the difference of the solutions of \eqref{eq:LP-j} at two points
$a,a'$, with the derivatives of $R$ of orders at most $k+2$, shows
$\|u^{(j)}(\cdot\,;a')-u^{(j)}(\cdot\,;a)\|_{(j+2)\mu_0}\le C|a'-a|$; all the weights which
occur are at most $(k+2)\mu_0$. Since $Z(t_0,c_0,\lambda)$ is the component $y$ of
$u(t_0;a)$ and the evaluation at $t_0$ is continuous on every space $\mathfrak X_\rho$, the
map $(c_0,\lambda)\mapsto Z(t_0,c_0,\lambda)$ is of class $C^k$.

For the fibres let $V(t;a)=u(t;a)$, $t\ge t_0$, be the solution on the graph. By what has been
proved, its derivatives of order $j$ with respect to $a$ have the growth $e^{j\mu_0(t-t_0)}$.
The proof of Theorem~\ref{thm:fibres}(b) applies with $c_0$ replaced by $a$: the formal
derivatives of $\eta=u-V$ of order $j$ with respect to $(a,\xi)$ are sought in the space
$\mathfrak Y_{\mu_1-j\mu_0}$; every term of the equation for such a derivative contains
either a derivative of $\eta$ of lower order or a difference of the values of a derivative
$D^i_uD^\alpha_\lambda R$ at $V+\eta$ and at $V$, which is bounded by $C|\eta|$ because the
derivatives of $R$ of the next order are bounded; the factors which are derivatives of $V$
or of $\lambda$ carry the weights $j'\mu_0$ and zero. Hence
$(c_0,\xi,\lambda)\mapsto\mathsf W^s(t_0,c_0;\xi;\lambda)$ is of class $C^k$; the same holds
for\/ $\mathsf W^u$.

\emph{Step 2: the time.} For $\sigma\in\R$ put $R^\sigma(t,u,\lambda)=R(t+\sigma,u,\lambda)$.
The family $R^\sigma$, with the parameter $(\sigma,\lambda)\in\R\times\Lambda$, satisfies
the hypotheses of Step~1: \ref{N1}--\ref{N3} are invariant under translations of the time,
and the derivatives with respect to $\sigma$ are derivatives of $R$ with respect to $t$. The
solutions of the system of $R^\sigma$ are the functions $t\mapsto u(t+\sigma)$, where $u$ is a
solution of the system of $R$. By the uniqueness in Theorems~\ref{thm:graph}(a)
and~\ref{thm:fibres}(a), the graph and the fibres of $R^\sigma$ are
$Z^\sigma(t,c,\lambda)=Z(t+\sigma,c,\lambda)$ and
$\mathsf W^{s,\sigma}(t_0,c_0;\xi;\lambda)=\mathsf W^s(t_0+\sigma,c_0;\xi;\lambda)$. Step~1
with $t_0=0$ shows that $(\sigma,c,\lambda)\mapsto Z(\sigma,c,\lambda)$ and
$(\sigma,c_0,\xi,\lambda)\mapsto\mathsf W^s(\sigma,c_0;\xi;\lambda)$ are of class $C^k$.

(b) By Lemma~\ref{lem:pb-reduced}(a),(b), for every $\lambda$ the cut-off system of\/
$\mathcal H_\lambda$ satisfies \ref{N1}--\ref{N3} with $k=r+3$ and with constants which do
not depend on $\lambda$, and its graph and fibres are those of the lemma. Its right-hand side
is of class $C^{r+5}$ in
$(s,w,\zeta,\lambda)$ with bounded derivatives of orders $1,\dots,r+5$: it is built from
$\mathsf h'$, whose derivatives of orders $1,\dots,r+5$ are bounded by \ref{P1}, from the
first derivatives of $N$ and $G$, and from the smooth function $\varphi(|\zeta|/\rho)$, which
is constant near $\zeta=0$. By (a) with $k=r+3$, the graph and the fibres are of class
$C^{r+3}$. We go through Step~4 of the proof of Theorem~\ref{thm:hyp}. The coefficients of the
forms $\mathfrak p_w$ and $d_w\mathfrak p_w$ are polynomials in the components of\/
$\mathsf Z$ and of\/ $\partial_w\mathsf Z$, so they are of class $C^{r+2}$ in
$(s,w,\lambda)$. The form $d_w\mathfrak a+\tau\,d_w\mathfrak p_w$ is nondegenerate on the
slices, uniformly, by \ref{pb-ND}, so the fields\/ $\mathsf X_\tau$ of \eqref{eq:hyp-U}
are of class $C^{r+2}$ in $(\tau,s,w,\lambda)$, and so are their flows\/ $\Psi_\tau$, by the
differentiable dependence of solutions on the initial data and on parameters
\cite[Chapter~V]{Hartman02}. The functions $b_\tau$ of \eqref{eq:hyp-b} involve
$P$, $x$, $\mathsf Dx=\partial_sx+\mathsf h'(J)\cdot\partial_Yx$, $\mathsf X_\tau P$ and
$\mathsf X_\tau x$, so they are of class $C^{r+2}$, and
$Q=(N+G)(s,w,\mathsf Z(s,w))$ is of class $C^{r+3}$. Hence the functions
$\widehat{\mathcal H}-\mathsf h=Q\circ\Psi_1-\int_0^1b_\tau\circ\Psi_\tau\,d\tau$ and
$\mathfrak G=\int_0^1\Psi_\tau^*\bigl(\mathfrak A_\tau(\mathsf X_\tau)\bigr)\,d\tau$ are of
class $C^{r+2}$, and so are $\Psi_s=\Psi_1(s,\cdot)$, its inverse \textup{(}implicit function
theorem\textup{)} and $\imath(s,\hat w)=(s,\Psi_s(\hat w),\mathsf Z(s,\Psi_s(\hat w)))$.
\end{proof}

\subsection{Frozen twist charts}\label{ss:pb-twist}
The twist charts of Parts~VI and~VII, the fold charts and the first graphs of the restricted
charts are all obtained by applying Theorem~\ref{thm:hyp} to a Hamiltonian which is
extended outside a part of the domain of a reduced chart. We fix these data.

\begin{definition}[elimination datum]\label{def:pb-datum}
Let\/ $\widetilde{\mathcal V}_0$ be an open subset of the domain of a reduced chart\/
$(\mathbb V,\vartheta,d,\Xi_0)$ with the Hamiltonian $\mathcal K_0$, at the centre. An
\emph{elimination datum} on it consists of the following objects.
\begin{enumerate}[label=\textup{(D\arabic*)},leftmargin=*]
\item Integers $q,q'\ge1$ with $q+q'=\dim\mathbb V/2$, an open set\/ $\mathbb W$ of the space
of the pairs $w=(Y,J)\in\R^q\times\R^q$, invariant under the translations of $Y$ by a
lattice\/ $\Gamma$ of finite index in $\Z^q$, and a number $\rho_1>0$, such that\/
$\mathbb V$ contains the set\/ $\mathbb D=(\mathbb W/\Gamma)\times\{\zeta\in\R^{2q'}:|\zeta|<
3\rho_1\}$, $\vartheta=J\cdot dY+P\cdot dx$ on it, $\zeta=(x,P)$, the set\/
$\mathbb W/\Gamma$ is bounded, and $\mathbb D\times(\R/d\Z)\subset\widetilde{\mathcal V}_0$.
\item Two integers, the \emph{order of the construction} $r_c$ and the \emph{reduced
order} $r$, with $3\le r\le r_c$ and $r+7\le b$; numbers $C_0$, a hyperbolic operator $L_0$ as
in Theorem~\ref{thm:hyp}; and an \emph{extended Hamiltonian}\/
$\widetilde{\mathcal H}_0=\mathsf h(J)+\widetilde N(s,w,\zeta)+\widetilde G_0(s,w,\zeta)$,
defined for all $w$ and\/ $|\zeta|<3\rho_1$, of period $d$ in $s$ and invariant under\/
$\Gamma$, which satisfies \ref{P1}--\ref{P3} with the order $r_c$, with $\widetilde N$ as in
Remark~\ref{rem:hyp}\ref{rem:hyp-N}, with $\epsilon_1\le\epsilon_1^0$ and with the
\emph{strict} inequality
\[
 \epsilon_2^{\rm c}:=\sup_s\|\widetilde G_0(s,\cdot)\|_{C^{r_c+6}}<\epsilon_2^0 ,
\]
where $\epsilon_1^0$, $\epsilon_2^0$, and below $\rho$, $M_1$, $\varphi$, are the numbers of
the
construction for the order $r_c$ (Section~\ref{ss:pb-param}); moreover $\widetilde N$ and
$\widetilde G_0$ are of class $C^{r+6}$ in all the variables, including $s$, with bounded
derivatives of orders at most $r+6$.
\item A function $\chi$ of class $C^\infty$ of $w$, invariant under\/ $\Gamma$, with values
in $[0,1]$ and bounded derivatives, whose support is contained in\/ $\mathbb W$ and is
compact modulo\/ $\Gamma$, and an open set\/ $\mathbb W^\circ$, invariant under\/ $\Gamma$, with
$\overline{\mathbb W^\circ}\subset\mathbb W$, on which $\chi=1$ and\/
$\widetilde{\mathcal H}_0=\mathcal K_0$ for\/ $|\zeta|<3\rho_1$.
\end{enumerate}
The objects of Theorem~\ref{thm:hyp} for\/ $\widetilde{\mathcal H}_0$ with the order $r_c$
are the objects \emph{at the centre}; they are those of Parts~VI and~VII. The set
\[
 \mathsf R=\bigl\{(w,\zeta,s)\in\mathbb D\times(\R/d\Z):\
 w\in\overline{\{\chi\ne0\}},\ |\zeta|\le2\rho\bigr\}
\]
is the \emph{reading region} of the datum, and\/
$\mathsf R^\circ=\{(w,\zeta,s):w\in\mathbb W^\circ,\ |\zeta|\le\rho\}$ is its \emph{unmodified
region}; the closure of\/ $\mathsf R^\circ$ is a compact subset of\/
$\mathbb D\times(\R/d\Z)$ \textup{(}modulo\/ $\Gamma$\textup{)}. If the reduced chart is the
frozen continuation of a frame\/ $\Psi$ with a margin on\/ $\widetilde{\mathcal V}_0$, we
require in addition that\/ $\Psi$ be of class $C^{r+6}$ on\/ $\mathbb D\times(\R/d\Z)$, with
bounded derivatives of orders at most $r+6$, and that\/ $\Psi$ and the Hamiltonian
$\mathcal K_0$ be of class $C^{r+2}$ on\/ $\widetilde{\mathcal V}_0$, jointly in the space
variables and the time; the conditions \textup{(D2)}, \textup{(D3)} give the class of\/
$\mathcal K_0$ only over\/ $\mathbb W^\circ$. All the regularity requirements and conclusions
below are stated in the reduced order $r$; the order $r_c$ fixes only the construction. In
Part~VIII we take $r=6$ for the twist charts, the fold charts and the charts of the second
level of the restricted charts, and $r=12$ for the first eliminations; $b=20$.
\end{definition}

For the data $(\hat F,E)$ near the centre we define the \emph{frozen extension}
\begin{equation}\label{eq:pb-extension}
 \widetilde{\mathcal H}_{\hat F,E}=\widetilde{\mathcal H}_0+\chi\,\Delta\mathcal K_{\hat F,E},
\end{equation}
where $\Delta\mathcal K_{\hat F,E}=\mathcal K_{\hat F,E}-\mathcal K_0$ on\/
$\mathbb D\times(\R/d\Z)$ and $\chi\Delta\mathcal K$ is put equal to zero for
$w\notin\mathbb W$; if the derivatives of\/ $\Delta\mathcal K$ of orders at most $r+6$ are
bounded, this function is of class $C^{r+6}$, because $\chi$ vanishes near the boundary
of\/ $\mathbb W$. Thus the extension of the centre is kept, and only the
change of the Hamiltonian of the chart is added, with the fixed cut-off function.

\emph{The data of Parts~VI and~VII.} If a twist chart is obtained by
Proposition~\ref{prop:ring-normal} from $\mathcal K_0=\mathsf h_0+N+G_0$, then $q=1$,
$\mathbb W=\R\times\mathsf P_0$, $\Gamma=\Z$, and $\widetilde{\mathcal H}_0$, $\chi$ are the
extension and the cut-off function of its proof: the function\/ $\mathsf h_0$ extended from
$\mathsf P_1'$, $\widetilde N=N_2(\cdot,\theta(J))+\chi(N-N_2)$ and $\widetilde G_0=\chi G_0$,
with $\mathbb W^\circ=\R\times\mathsf P_1'$. The cut-off function of that proof is equal to
one on\/ $\mathsf P_1'$ and vanishes outside\/ $\mathsf P_0$; we take it with compact support
in\/ $\mathsf P_0$, as we may, for instance with its transition inside the set of the points
of\/ $\mathsf P_0$ whose distance from\/ $\mathsf P_1$ is less than three quarters of the
distance from\/ $\mathsf P_1$ to the complement of\/ $\mathsf P_0$ \textup{(}as in the proof
of Lemma~\ref{lem:fc-normal}\textup{)}, so that \textup{(D3)} holds. Then
\begin{equation}\label{eq:pb-reading-inclusion}
 \mathsf R\subset\{J\in\overline{\mathsf P_0},\ |\zeta|\le2\rho\}\times(\R/d\Z).
\end{equation}
The hypotheses of Proposition~\ref{prop:ring-normal} for $\mathcal K_0+\Delta\mathcal K$,
with the same $\mathsf h_0$ and $N$, lead in its proof to the extended Hamiltonian
\eqref{eq:pb-extension}, because that extension depends on\/ $\mathsf h_0$, $N$ and the cut-off
functions only and is linear in $G$. The same holds for the fold charts, obtained by
Lemma~\ref{lem:fc-normal} at the fixed energy $E_0$ \textup{(}by its last sentence the
objects at an energy are those of Theorem~\ref{thm:hyp} for the system at this energy, with
the extension of its proof\textup{)}, for the charts of Proposition~\ref{prop:ring-family}
in the coordinates of Lemma~\ref{lem:ring-floquet} \textup{(}see
Proposition~\ref{prop:pb-twist}(e)\textup{)}, and for the first eliminations of
Propositions~\ref{prop:turn-graph} and~\ref{prop:senior}, in which the remainder ($R_1$,
respectively $R$) is multiplied by a cut-off function of the kept actions and nothing is
changed where this function is one. The order $r_c$ is limited by the class of the reduced
chart; the elimination by Theorem~\ref{thm:hyp} uses six more derivatives than the order it
provides. For the charts of Part~III condition \ref{O1} gives $r=k_{\mathrm K}+12$, and
$r=k_{\mathrm K}+17$ where a second elimination follows, so $r_c\ge k_{\mathrm K}+6$ for the
twist charts of the edges and for the first eliminations; for the fold charts
$r_c=\max(k_{\mathrm K},k_{\mathrm F})+12$ \textup{(}condition \ref{O6}\textup{)}; and for the
families and the strips Propositions~\ref{prop:ring-family} and~\ref{prop:ring-normal} are
applied on model charts of class at least $k_{\mathrm K}+5$
\textup{(}Section~\ref{sec:dyn-models}\textup{)}, so that $r_c\ge k_{\mathrm K}-1$. Since
$k_{\mathrm K}=137$ (Section~\ref{sec:kam}), $r_c\ge136\ge b-1$ in all the cases. The strict inequality in
\textup{(D2)} follows from condition \ref{O13}: the extension multiplies $G_0$ by $\chi$, and
the threshold $\xi_0$ of these statements is chosen so that the error of the extended
Hamiltonian is at most $\epsilon_2^0$. The joint smoothness in \textup{(D2)}, the classes of
the frame and of the Hamiltonian $\mathcal K_0$ are checked in Remark~\ref{rem:pb-classes}.

\begin{remark}[the classes of the frames]\label{rem:pb-classes}
With the reduced orders, Definition~\ref{def:pb-datum} requires $\widetilde N$, $\widetilde
G_0$
and the frame to be of class $C^{12}$ jointly in $(v,s)$ for the twist, fold and second-level
charts, and of class $C^{18}$ for the first charts of the restricted charts;
Lemma~\ref{lem:pb-normal} requires in addition the class $C^{b+5}$ for the extended
Hamiltonian of the first charts at the centre, hence $C^{b+6}=C^{26}$ for their frames,
one derivative of which enters the Hamiltonian; on the margin set the frame and the
Hamiltonian $\mathcal K_0$ are required to be of class $C^{r+2}$. In all the charts of Remark~\ref{rem:pb-times} the function $N$ does not depend on $s$,
and the time enters the coordinate change only through the clock angle $t$, in trigonometric
polynomials of $t$ or in integrals with respect to $t$ of functions of the same class; so the
class jointly in $(v,s)$ is the class in the space variables, which we now read off, on the
whole domain of the chart. The Hamiltonian $\mathcal K_0=c^{-1}(k_\Psi+\kappa
h_{F_0}(\Psi,E_0))$ \textup{(}Lemma~\ref{lem:pb-frame}(a)\textup{)} involves one derivative
of the frame and of the function $R$ of \eqref{eq:pb-frame}, which in every case is given
explicitly with the coordinate change and has at least its class; so $\mathcal K_0$ has at
least the class of the frame minus one. The
level function $h_{F_0}$ is analytic (Lemma~\ref{lem:level-F}).
\begin{enumerate}[label=\textup{(\arabic*)},leftmargin=*]
\item \emph{Edge charts} (Proposition~\ref{prop:edge-field}, used with
$r=k_{\mathrm K}+12$ by \ref{O1}): the change \eqref{eq:edge-variables} is affine, and the
shift
of Lemma~\ref{lem:frozen} is the gradient of a trigonometric polynomial in the angles and $t$
whose coefficients are Fourier coefficients of the reductions of $V_0$, $V_1$, of class
$C^{r+4}$ by \ref{F1}; the frame and the Hamiltonian are of class $C^{r+3}$. The function
$N=\frac12P\cdot\mathsf KP+V_s(\psi)-V_s(\psi_\circ)$ is analytic.
\item \emph{Node charts} (Theorem~\ref{thm:fullnode}): $U_*$ is the integral in $t$ of
$V_*-\bar V_*$, where $V_*=\mathsf r_{E_*}B_*(\cdot,\cdot,z_*)$ is of class $C^{r+4}$ in
$(x,t)$; the change \eqref{eq:node-variables} and the Hamiltonian are of class $C^{r+3}$, with
$r\ge k_{\mathrm K}+12$.
\item \emph{Free turns} (Proposition~\ref{prop:turn-first}): the generating function $S$ of
Lemma~\ref{lem:homological} is a finite trigonometric sum in $(x,t)$ with coefficients of
class $C^{r_1}$, $r_1=r+12$ (by \ref{T1}), its flow is of class $C^{r_1-1}$, and the change
\eqref{eq:turn-variables} is analytic; the frame and the Hamiltonian are of class
$C^{r+11}$, with $r=k_{\mathrm K}+17$. The function $N$ of \eqref{eq:turn-K} is analytic, and
the extension in the proof of Proposition~\ref{prop:turn-graph} is smooth.
\item \emph{Old-wall strips} (Proposition~\ref{prop:senior}): a node chart as in (2), the
linear change \eqref{eq:senior-separation}, and $N=\frac{\mathsf A}2P_1^2+\mathsf V(x_1)-
\mathsf V(0)$, which does not depend on $s$ and is of class $C^{r'+6}$ with the order $r'$ of
the proposition.
\item \emph{Fold charts} (Lemma~\ref{lem:fc-average}(b)): $\Xi=\Xi_0\circ\Phi\circ W^{-1}$ is
of class $C^{r+6}$; $\Phi$ is the time-$\lambda$ map of a generating function which is a
trigonometric polynomial in $t$ (Lemma~\ref{lem:fc-homological}), and $W$ does not depend on
$t$. The function $N(\zeta;J,E_0)$ is of class $C^{r+6}$ and does not depend on $s$; the
coefficients of its quadratic part, which enter $\widetilde N$, are of class $C^{r+4}$.
\item \emph{Families, strips, inner stations and second levels}: the map\/ $\Phi$ of
Lemma~\ref{lem:ring-floquet} and the rescalings \eqref{eq:turn-second},
\eqref{eq:second-scaling} are analytic and do not depend on $s$; so are the linear maps\/
$\varpi$ of the strips \textup{(}Section~\ref{ss:nodes-saddle}\textup{)}, and, for the inner
stations of a free turn, the shift of the momenta of Lemma~\ref{lem:turn-ends}, the gradient
of a function of the angles which is built from the harmonics of $W$ and does not depend on
the time, and the affine change of Lemma~\ref{lem:edge-chart}; the model charts are of class
at least $k_{\mathrm K}+5$
(Section~\ref{sec:dyn-models}). For a second level the Hamiltonian $\mathcal K_{2,0}$ is
obtained from $\widehat{\mathcal H}_{1,0}$, which by Lemma~\ref{lem:pb-param}(b) at the centre
is of class $C^{r'+2}$ jointly for every $r'\le r_1^c$ for which the first datum is of class
$C^{r'+6}$ jointly.
\end{enumerate}
In every case the classes obtained are at least $C^{k_{\mathrm K}+5}=C^{142}$, the class of the
model charts, so they exceed $C^{140}$, far above the classes required. What is used from Part~III is only that the data
$B_*$, $V_0$, $V_1$, $R_0$ and the generating functions have the classes stated there as
functions on $\T^n\times D$, hence jointly in the angles, which include the clock angle.
\end{remark}

\begin{definition}[reading region]\label{def:pb-reading}
For an elimination datum the \emph{reading region} is the set\/ $\mathsf R$ of
Definition~\ref{def:pb-datum}. For a twist chart obtained by
Proposition~\ref{prop:ring-normal} it is the reading region of the corresponding datum,
formed with the extension and the cut-off function of the proof of the proposition; by
\eqref{eq:pb-reading-inclusion} it lies in the set\/
$\{J\in\overline{\mathsf P_0},\ |\zeta|\le2\rho\}\times(\R/d\Z)$, where $\rho$ is the number
of Theorem~\ref{thm:hyp} used in the proof of the proposition. For a chart of
Proposition~\ref{prop:ring-family} it is the image under the map\/ $\Phi\times\id$ of the
reading region of the chart in the coordinates of Lemma~\ref{lem:ring-floquet}, whose angle
has the period one; for a fold chart it is the reading region of the datum of
Lemma~\ref{lem:fc-normal}. In all these cases the reading region is compact, because the
support of the cut-off function is compact modulo $\Gamma$.
\end{definition}

Figure~\ref{fig:reading-region} shows the regions of an elimination datum of a twist chart.

\input{figures/fig-reading-region}

\begin{lemma}[frozen elimination]\label{lem:pb-elim}
Let an elimination datum be given, let\/ $\hat U_1\subset Y$ be an open neighbourhood
of\/ $\mathsf eF_0$ and $J_1\ni E_0$ an open interval, and let\/ $\mathcal K_{\hat F,E}$,
$(\hat F,E)\in\hat U_1\times J_1$, be Hamiltonians on\/ $\mathbb D\times(\R/d\Z)$ such
that\/ $\mathcal K_{\mathsf eF_0,E_0}=\mathcal K_0$ and:
\begin{enumerate}[label=\textup{(\roman*)},leftmargin=*]
\item $(\hat F,E,v,s)\mapsto\Delta\mathcal K_{\hat F,E}(v,s)$ is of class $C^{r+6}$ along
smooth families on\/ $\hat U_1\times J_1\times\mathbb D\times(\R/d\Z)$, and for every smooth
family $\gamma$ the derivatives of\/ $\Delta\mathcal K_{\gamma(e),E}(v,s)$ of orders at most
$r+6$ are bounded for $(e,E)$ in compact sets and all $(v,s)$;
\item the derivatives of\/ $\Delta\mathcal K_{\hat F,E}$ of orders at most $r+6$ with
respect to $(v,s)$ tend to zero uniformly on\/ $\mathbb D\times(\R/d\Z)$ as
$(\hat F,E)\to(\mathsf eF_0,E_0)$.
\end{enumerate}
Then there are an open neighbourhood\/ $\hat U\subset\hat U_1$ of\/ $\mathsf eF_0$ and an
open interval $J\ni E_0$ with the following properties for $(\hat F,E)\in\hat U\times J$.
\begin{enumerate}[label=\textup{(\alph*)},leftmargin=*]
\item $\widetilde{\mathcal H}_{\hat F,E}$ satisfies \ref{P1}--\ref{P3} with the order $r$,
with $\epsilon_2<\epsilon_2^0$, and \ref{pb-ND} with a constant independent of $(\hat F,E)$.
Let\/ $\mathsf Z_{\hat F,E}$, $\Psi_{s;\hat F,E}$, $\widehat{\mathcal H}_{\hat F,E}$,
$\mathfrak G_{\hat F,E}$, $\imath_{\hat F,E}$ and\/ $\mathsf W^{s,u}_{\hat F,E}$ be the objects
of Lemma~\textup{\ref{lem:pb-reduced}} for it, formed with the cut-off system of the
construction for the order $r_c$; for $(\hat F,E)=(\mathsf eF_0,E_0)$ they are the objects at
the centre, that is, those of Theorem~\textup{\ref{thm:hyp}} and
Remark~\textup{\ref{rem:hyp}(1)} for\/ $\widetilde{\mathcal H}_0$ with the order $r_c$.
\item These objects are of class $C^{r+3}$ \textup{(}the graph and the fibres\textup{)},
respectively $C^{r+2}$ \textup{(}the canonization, its inverse,\/ $\imath$, $\mathfrak G$
and $\widehat{\mathcal H}-\mathsf h$\textup{)}, along smooth families, in all the variables
including the time; the flow of the cut-off system \eqref{eq:pb-cut} is of class $C^{r+5}$
along smooth families.
\item \emph{Locality.} If\/ $\mathcal K_{\hat F,E}=\mathcal K_{\hat F',E'}$ on the reading
region\/ $\mathsf R$, then all the objects of\/ \textup{(a)} for $(\hat F,E)$ and for
$(\hat F',E')$ coincide.
\item On the unmodified region\/ $\mathsf R^\circ$ the cut-off system of\/
$\widetilde{\mathcal H}_{\hat F,E}$ coincides with the system of\/ $\mathcal K_{\hat F,E}$.
\end{enumerate}
\end{lemma}

\begin{proof}
(a) Only $\widetilde G_{\hat F,E}=\widetilde G_0+\chi\Delta\mathcal K_{\hat F,E}$ depends on
$(\hat F,E)$. It is continuous, of class $C^{r+6}$ in $(w,\zeta)$ with derivatives continuous
in all the variables by (i), and by (ii)
\[
 \sup_s\bigl\|\chi\,\Delta\mathcal K_{\hat F,E}(s,\cdot)\bigr\|_{C^{r+6}}\to0 ,
\]
because $\chi$ has bounded derivatives and vanishes outside\/ $\mathbb W$. Since the norm of
$C^{r+6}$ is at most that of $C^{r_c+6}$, the strict inequality of \textup{(D2)} allows us to
choose $\hat U$, $J$ such that $\epsilon_2<\epsilon_2^0$ for the order $r$. The Hamiltonian\/
$\widetilde{\mathcal H}_0$ satisfies \ref{pb-ND} (it satisfies the hypotheses of
Theorem~\ref{thm:hyp} with the order $r_c$), and\/
$\sup_s\|\chi\Delta\mathcal K_{\hat F,E}\|_{C^2}\to0$; by
Lemma~\ref{lem:pb-reduced}(d), after decreasing $\hat U$ and $J$,
$\widetilde{\mathcal H}_{\hat F,E}$ satisfies \ref{pb-ND} with twice the constant. The last
assertion is Lemma~\ref{lem:pb-reduced}(e).

(b) Let $\gamma:G\to\hat U$ be a smooth family and $\Lambda\Subset G\times J$ open. By (i)
the functions $G(s,w,\zeta,\lambda)=\widetilde G_{\gamma(e),E}(s,w,\zeta)$, $\lambda=(e,E)
\in\Lambda$, are of class $C^{r+6}$ in all the variables, with bounded derivatives of orders
at most $r+6$, since\/ $\overline\Lambda$ is compact, $\chi$ has bounded derivatives which
vanish outside\/ $\mathbb W$, and $\widetilde G_0$ has bounded derivatives.
Lemma~\ref{lem:pb-param}(b)
gives the assertion for the objects of (a); the flow of the cut-off system,
whose right-hand side is of class $C^{r+5}$, is of class $C^{r+5}$
\cite[Chapter~V]{Hartman02}.

(c) By Lemma~\ref{lem:pb-cut}(c) the right-hand side of the cut-off system at a point
$(s,w,\zeta)$ depends only on the first derivatives of $\widetilde N$ and of
$\widetilde G_{\hat F,E}$ at this point if\/ $|\zeta|<2\rho$, and not at all on
$(\hat F,E)$ if\/ $|\zeta|\ge2\rho$. If $\chi(w)\ne0$, the derivatives of
$\chi\Delta\mathcal K$ at the point are determined by $\Delta\mathcal K$ on a neighbourhood
of the point contained in\/ $\mathsf R$. If $\chi(w)=0$ and $w$ is a limit of points where
$\chi\ne0$, the point lies in\/ $\mathsf R$ and the derivatives are determined by the values
on\/ $\mathsf R$ by continuity; otherwise they vanish. Hence the cut-off system is the same
for the two data. Its graph and its fibres are determined by it
\textup{(}Lemma~\ref{lem:pb-reduced}(a)\textup{)}. The fields\/ $\mathsf X_\tau$, their flows,
the functions $b_\tau$ and\/ $\mathfrak G$ of Step~4 of the proof of Theorem~\ref{thm:hyp}
are determined by\/ $\mathsf Z$, by $\mathsf h$ and by the forms $J\cdot dY$, $P\cdot dx$,
and the function $Q$ of Step~4 is the value of\/ $\widetilde{\mathcal H}-\mathsf h$ on the
graph, where\/ $|\zeta|\le\rho/2$. (d) follows from Lemma~\ref{lem:pb-cut}(c) and
\textup{(D3)}, since $\widetilde{\mathcal H}_{\hat F,E}=\mathcal K_{\hat F,E}$ there.
\end{proof}

\begin{proposition}[frozen twist charts]\label{prop:pb-twist}
Let\/ $\mathsf T_0$ be a twist chart of\/ $\Reg_{F_0,E_0}$ obtained by
Proposition~\textup{\ref{prop:ring-normal}} from a reduced chart\/ $\Xi_0=\ell_{F_0,E_0}\circ
\Psi$ with a frame\/ $\Psi$ which has a margin on\/ $\widetilde{\mathcal V}_0$, and suppose
that the corresponding elimination datum satisfies Definition~\textup{\ref{def:pb-datum}}.
Let\/ $\mathcal K_{\hat F,E}$ be the Hamiltonian of the frozen continuation
\eqref{eq:pb-frozen-K}. There are an open neighbourhood\/ $\hat U$ of\/ $\mathsf eF_0$ in $Y$
and an open interval $J\ni E_0$ such that for $(\hat F,E)\in\hat U\times J$ the following
holds.
\begin{enumerate}[label=\textup{(\alph*)},leftmargin=*]
\item The Hamiltonian of the reduced chart\/ $\Xi_{\hat F,E}$ satisfies the hypothesis of
Lemma~\textup{\ref{lem:pb-reduced}(f)} for\/ $\mathsf T_0$: it is
$\mathsf h_0+N+G$ with $\sup_s\|G-G_0\|_{C^{r+6}}<\delta_0$ on\/ $\mathbb D\times(\R/d\Z)$,
where $\delta_0$ is the number of that lemma. So
the construction of the proof of Proposition~\textup{\ref{prop:ring-normal}}, with the same
extension, the same cut-off functions and the
numbers of the construction for $r_c$, gives objects\/ $\mathsf T_{\hat F,E}$: the map\/
$\imath_{\hat F,E}$,
the tube\/ $\mathcal N_{\hat F,E}$, the sign $\sigma$, the interval\/
$\mathsf P=\sigma\mathsf P_1$, the function\/ $\mathsf h(p)=\sigma\mathsf h_0(\sigma p)$, the
functions $g_{\hat F,E}$, $\mathfrak G_{\hat F,E}$, the fibres\/
$\mathsf W^{s,u}_{\hat F,E}$ and the numbers $\mathsf t_\pm$, $\mu_f$, $C_f$, $r_f$; all
except\/ $\imath$, $\mathcal N$, $g$, $\mathfrak G$ and the fibres are those of\/
$\mathsf T_0$. These objects satisfy all the requirements of a twist chart of class $C^{r+1}$
in $\Reg_{\hat F,E}$, with \ref{T4r} in the form of Lemma~\textup{\ref{lem:pb-reduced}(f)}
\textup{(}the hypothesis\/ $|\xi_0|<r_f/C_f$ and the bound for\/ $|\xi(s)|$ with the constant
$C_f$ of\/ $\mathsf T_0$, the bounds for the derivatives with a constant $C_f'\ge C_f$
independent of $(\hat F,E)$\textup{)}, except possibly the injectivity of\/
$\Xi_{\hat F,E}\circ\imath$; if\/
$\Psi$ is injective on the part of\/ $\mathbb D\times(\R/d\Z)$ where $|\zeta|<\rho$, in
particular if it is injective on\/ $\mathbb D\times(\R/d\Z)$, they form a twist chart. For
$\hat F=\mathsf eF$ with $F$ in the sector, and for such a\/ $\Psi$, it is a twist
chart of\/ $\Reg_{F,E}$ in the sense of Definition~\textup{\ref{def:ring-twist}}, with the
constant $\max(C_f,C_f')$ in \ref{T4r} and with the same twist bounds; the first part of
\ref{T4r} holds moreover for\/ $|\xi_0|<r_f/C_f$ with the constant $C_f$ of\/
$\mathsf T_0$, and this is the form which is used in
Sections~\ref{sec:sides}--\ref{sec:covering}. For
$(\hat F,E)=(\mathsf eF_0,E_0)$ it is\/ $\mathsf T_0$.
\item \emph{Regularity.} Along smooth families the following maps are of class $C^{r+1}$ in
all their arguments: $(\hat F,E,s,a,p)\mapsto\imath_{\hat F,E}(s,a,p),\ g_{\hat F,E}(s,a,p),\
\mathfrak G_{\hat F,E}(s,a,p)$; $(\hat F,E,s,a,p,\xi)\mapsto\mathsf W^{s,u}_{\hat F,E}(s,a,p,
\xi)$; $(\hat F,E,t_0,t_1,x)\mapsto\varphi^{\hat F,E}_{t_1,t_0}(x)$, the restricted flow of
Section~\textup{\ref{ss:ps-setting}(iv)}, on its open domain; $(\hat F,E,x)\mapsto
f_{\hat F,E}(x)$, the step; and $(\hat F,E,v,s,t)\mapsto\Phi^t_{\hat F,E}(v,s)$, the flow of
the system of the chart on the lift of\/ $\widetilde{\mathcal V}_0$ \textup{(}the time
lifted\textup{)}, on its open domain. In particular all
these maps are $(r+1)$-regular, and they are \emph{regular with $r$ space derivatives}: their
derivatives with respect to the space variables of orders at most $r$ are regular. With
$r=6$ this gives the four space derivatives used in Section~\ref{sec:sides}. The tube is
$\mathcal N_{\hat F,E}=\{|\zeta|<\rho,\ (\Psi_{s;\hat F,E}^{-1}(Y,J))_2\in\mathsf P_1\}$.
\item \emph{Locality.} All the objects of\/ $\mathsf T_{\hat F,E}$ are determined by the
restriction of\/ $\mathcal K_{\hat F,E}$ to the reading region\/ $\mathsf R$
\textup{(}Definition~\textup{\ref{def:pb-reading}}\textup{)}, hence by the restriction of\/
$\hat F$ to the union of the segments over the image under\/ $\Psi$ of the reading region,
which is a compact subset of\/ $\T^n\times\mathcal U^\varrho$.
\item \emph{Full stay.} Every solution of the system of\/ $\mathcal K_{\hat F,E}$, defined
for all $s\in\R$, with values in the unmodified region $\{J\in\mathsf P_1',\ |\zeta|\le\rho\}$,
lies on the graph\/ $\{\zeta=\mathsf Z_{\hat F,E}(s,w)\}$, and its coordinates
$\hat w=\Psi^{-1}_{s;\hat F,E}(w)$ form a solution of the restricted system.
\item \emph{Families and folds.} If\/ $\mathsf T_0$ is obtained by
Proposition~\textup{\ref{prop:ring-family}}, with the model $K_*$, the map\/ $\Phi$ of
Lemma~\textup{\ref{lem:ring-floquet}} and the error strictly less than the number $\xi_0$ of
that proposition, then \textup{(a)}--\textup{(d)} hold with Proposition~\ref{prop:ring-family}
in place of Proposition~\ref{prop:ring-normal}, the objects being the images under\/
$\Phi\times\id$ of those obtained in the coordinates of\/ $\Phi$. If\/ $\mathsf T_0$ is a fold
chart obtained by Lemma~\textup{\ref{lem:fc-normal}}, then \textup{(a)}--\textup{(d)} hold
with ``twist chart'' replaced by ``fold chart''.
\end{enumerate}
We write $\mathcal G_{\hat F,E}$ for the graph, $\mathsf W^{s,u}_{\hat F,E}$ for the fibres,
$f_{\hat F,E}$ for the step, $\Phi^t_{\hat F,E}$ for the flow and
$\mathcal X_{\hat F,E}=\partial_s+X_{\mathcal K_{\hat F,E}}$ for the field of the system of
the frozen chart.
\end{proposition}

\begin{proof}
We first check the hypotheses (i), (ii) of Lemma~\ref{lem:pb-elim} for the Hamiltonians
$\mathcal K_{\hat F,E}$, with $\hat U_1=\hat U_0$ and $J_1=J_0$; we use
Lemma~\ref{lem:pb-frame}(b),(c). The frame is of class $C^{r+6}$ on\/
$\mathbb D\times(\R/d\Z)$ with bounded derivatives, its image lies in the compact set\/
$\mathsf K_\Psi$, on which the derivatives of $h_{\gamma(e)}$ of orders at most $b\ge r+7$
are bounded for $e$ in compact sets (Lemma~\ref{lem:pb-level}(c)); this gives (i), and (ii) is
the estimate of Lemma~\ref{lem:pb-frame}(c) on\/ $\mathbb D\times(\R/d\Z)$. Let $\hat U$, $J$
be as in Lemma~\ref{lem:pb-elim}, decreased so that also
$\sup_s\|\Delta\mathcal K_{\hat F,E}\|_{C^{r+6}}$ is less than the number $\delta_0$ of
Lemma~\ref{lem:pb-reduced}(f) for\/ $\mathsf T_0$; this is possible by
Lemma~\ref{lem:pb-frame}(c).

(a) The function $\mathcal K_{\hat F,E}=\mathsf h_0+N+(G_0+\Delta\mathcal K_{\hat F,E})$
is a Hamiltonian of the reduced chart\/ $\Xi_{\hat F,E}$ of\/ $\Reg_{\hat F,E}$
(Lemma~\ref{lem:pb-frame}(b)), with the same\/ $\mathsf h_0$ and $N$ as\/ $\mathcal K_0$, and
the difference of the third terms is less than $\delta_0$ in $C^{r+6}$; by \ref{O13} the
centre satisfies the hypotheses of Proposition~\ref{prop:ring-normal} with the order $r_c$ and
$\epsilon_2<\xi_0$. Lemma~\ref{lem:pb-reduced}(f) gives the assertion; the construction uses
the extended Hamiltonian \eqref{eq:pb-extension}, as was remarked after
Definition~\ref{def:pb-datum}. The objects which do not depend on the graph are those of the
centre. The
proposition does not use the analyticity of the perturbation, so it applies to the level
of $H+\hat F$. The graph lies in the set where $|\zeta|\le\rho/2$
\textup{(}Lemma~\ref{lem:pb-reduced}(a)\textup{)}, so the injectivity follows from that of\/
$\Psi$ on the part of\/ $\mathbb D\times(\R/d\Z)$ where $|\zeta|<\rho$, as in
Lemma~\ref{lem:pb-frame}(b). For $\hat F=\mathsf eF$
the chart is a reduced chart of\/ $\Reg_{F,E}$ by Lemma~\ref{lem:pb-frame}(b). The twist bounds
concern\/ $\mathsf h=\sigma\mathsf h_0(\sigma\cdot)$, which is not changed.

(b) In the proof of Proposition~\ref{prop:ring-normal}
\[
 \imath_s(a,p)=\bigl(\Psi_s(a,\sigma p),\mathsf Z(s,\Psi_s(a,\sigma p))\bigr),\qquad
 g(s,a,p)=\sigma\bigl(\widehat{\mathcal H}-\mathsf h_0\bigr)(s,a,\sigma p),
\]
the function\/ $\mathfrak G$ is that of \eqref{eq:hyp-form}, and the fibre maps are
$\mathsf W^{s,u}(s,a,p,\xi)=\mathsf W^{s,u}_{\rm cut}(s,\Psi_s(a,\sigma p);\xi)$, where\/
$\mathsf W^{s,u}_{\rm cut}$ are the fibres of the cut-off system and $\xi$ is written in a
fixed basis of\/ $\mathsf E_\mp$. By Lemma~\ref{lem:pb-elim}(b) these maps are of class
$C^{r+2}$ along smooth families. The restricted Hamiltonian\/ $\mathsf h(p)+g$ is of class
$C^{r+2}$, so the restricted field is of class $C^{r+1}$ and its flow is of class $C^{r+1}$ in
$(\hat F,E,t_0,t_1,x)$ along smooth families \cite[Chapter~V]{Hartman02}; the step is
$f=\varphi_{d,0}$. The Hamiltonian $\mathcal K_{\hat F,E}=\mathcal K_0+
\Delta\mathcal K_{\hat F,E}$ is of class $C^{r+2}$ along smooth families on\/
$\widetilde{\mathcal V}_0$: $\mathcal K_0$ is of class $C^{r+2}$ there by
Definition~\ref{def:pb-datum}, and $\Delta\mathcal K_{\hat F,E}$ by
Lemma~\ref{lem:pb-frame}(c), since $b\ge r+7$ and $b_\Psi\ge r+2$. So the field of the
system is of class $C^{r+1}$ along smooth families, and so is its flow on the lift of\/
$\widetilde{\mathcal V}_0$, on its open domain \cite[Chapter~V]{Hartman02}. The derivatives of orders at most $r$ with respect to the space variables
of maps of class $C^{r+1}$ along smooth families are of class $C^1$ along smooth families,
hence regular. The formula for the tube is that of the
proof of Proposition~\ref{prop:ring-normal}.

(c) The assertion follows from Lemma~\ref{lem:pb-elim}(c), which concerns the reading
region of the datum, and from Lemma~\ref{lem:pb-frame}(d); the tube and the fibres
restricted to the bases over\/
$\mathsf P$ are obtained from the objects of Lemma~\ref{lem:pb-elim} and from the fixed data.
The image under\/ $\Psi$ of the reading region has its closure in the compact set\/
$\mathsf K_\Psi$, and the segments over\/ $\mathsf K_\Psi$ lie in\/
$\T^n\times\mathcal U^\varrho$ by Lemma~\ref{lem:pb-level}(a).

(d) By Lemma~\ref{lem:pb-elim}(d) such a solution is a solution of the cut-off system with
bounded $\zeta$; by Theorem~\ref{thm:graph}(b) and Lemma~\ref{lem:pb-reduced}(a) it lies on the
graph, and by Lemma~\ref{lem:pb-reduced}(c) its coordinates on the graph form a solution of the
restricted system.

(e) Let\/ $\Phi$ be the map of Lemma~\ref{lem:ring-floquet}. Since no cycle of the family
has a negative real multiplier, $\Phi$ has the angle $Y$ of period one and is injective on
$\T\times\mathsf P_0\times\{|\zeta|<3\rho_1\}$ \textup{(}Proposition~\ref{prop:ring-family},
Lemma~\ref{lem:ring-floquet}(d)\textup{)}.
The map
$\Psi\circ(\Phi\times\id)$ is a frame (with $R$ replaced by $R+c\,R_0$, by
Lemma~\ref{lem:ring-floquet}(a)), which has a margin on the preimage of\/
$\widetilde{\mathcal V}_0$ and is injective wherever\/ $\Psi$ is, and its frozen continuation is
$\Xi_{\hat F,E}\circ(\Phi\times\id)$, with the Hamiltonian $\mathcal K_{\hat F,E}\circ\Phi=
\mathsf h_0+N+(\mathcal K_{\hat F,E}-K_*)\circ\Phi$. The proof of
Proposition~\ref{prop:ring-family} is the application of Proposition~\ref{prop:ring-normal}
to the reduced chart $\Xi_0\circ(\Phi\times\id)$, followed by the transport of the objects
by\/ $\Phi\times\id$. Hence
\textup{(a)}--\textup{(d)} for the coordinates of\/ $\Phi$ give the assertion, the error
being less than $\xi_0$ for $(\hat F,E)$ near the centre by the strict inequality and
Lemma~\ref{lem:pb-frame}(c). For a fold chart the same argument applies to the proof of
Lemma~\ref{lem:fc-normal} at the energy $E_0$, without the lower bound for the twist.
\end{proof}

The interval $J$ of energies is in general much shorter than the interval\/ $\cI$ of
Parts~VI and~VII; this is harmless, since only a neighbourhood of the centre is used.

\begin{proposition}[frozen charts on restricted charts]\label{prop:pb-nested}
Let\/ $\Xi_{1,0}=\ell_{F_0,E_0}\circ\Psi_1$ be a reduced chart of\/ $\Reg_{F_0,E_0}$, with a
frame\/ $\Psi_1$ which has a margin on\/ $\widetilde{\mathcal V}_{1,0}$ and is injective
there, and let an elimination datum be given on it, with the orders $r_1^c$ and $r_1$, the
step $d$, a
set\/ $\mathbb W$ of $q$ pairs, $1\le q<m$, the unmodified set\/ $\mathbb W^\circ$ and the
reading region\/ $\mathsf R_1$. Let $\imath_{1,0}$, $\Psi_{s;0}$, $\widehat{\mathcal H}_{1,0}$
be its first graph, its canonization and its restricted Hamiltonian, and let\/ $\mathbb W'$ be
an open set, invariant under\/ $\Gamma$, with compact closure modulo\/ $\Gamma$, such that
$\Psi_{s;0}(\overline{\mathbb W'})\subset\mathbb W^\circ$ for all $s$; then
$(\mathbb W',\hat J\cdot d\hat Y,d,\Xi_{1,0}\circ\imath_{1,0})$ is a restricted chart
\textup{(}Section~\textup{\ref{ss:ring-restricted}}\textup{)}. Let
\[
 \Theta:\widetilde{\mathcal V}_2\to(\mathbb W'/\Gamma)\times(\R/d\Z),\qquad
 (v_2,s')\mapsto(\hat w,s),
\]
be a local diffeomorphism, defined on an open subset of\/ $\mathbb V_2\times(\R/d_2\Z)$, where
$\mathbb V_2$ carries a $1$-form $\vartheta_2$ with symplectic differential, such that
$s=\kappa_2s'+\kappa_2'$ with constants $\kappa_2>0$, $\kappa_2'$, $\kappa_2d_2/d$ a positive
integer, and $\Theta^*(\hat J\cdot d\hat Y)=c_2\vartheta_2-k_\Theta\,ds'+\beta_2+dR_2$ with a
constant $c_2\ne0$, a function $k_\Theta$, a closed form $\beta_2$ and a function $R_2$.
Then $\Xi_{2,0}=\Xi_{1,0}\circ\imath_{1,0}\circ\Theta$ satisfies \eqref{eq:ring-reduced}
with the constant $c_1c_2$ and the Hamiltonian
$\mathcal K_{2,0}=c_2^{-1}(k_\Theta+\kappa_2\widehat{\mathcal H}_{1,0}\circ\Theta)$. Let a
twist
chart on this restricted chart be obtained by Proposition~\textup{\ref{prop:ring-normal}} or
Proposition~\textup{\ref{prop:ring-family}}, with an elimination datum on an open set\/
$\widetilde{\mathcal V}_{2,0}\subset\widetilde{\mathcal V}_2$ with the orders $r_2^c$ and
$r_2$, such that\/ $\Theta$ is of class $C^{r_2+6}$, with bounded derivatives of orders at
most $r_2+6$,
on the set\/ $\mathbb D_2\times(\R/d_2\Z)$ of \textup{(D1)}, and $r_1\ge r_2+5$ \textup{(}in
Part~VIII, $r_1=12$, $r_2=6$\textup{)}. If\/ $\Theta$ is of class $C^{r_2+7}$ \textup{(}in the
applications it is analytic,
Remark~\textup{\ref{rem:pb-classes}(6))}, the joint smoothness of \textup{(D2)} for the
second datum is automatic: by Lemma~\textup{\ref{lem:pb-param}(b)} at the centre,
$\widehat{\mathcal H}_{1,0}-\mathsf h_1$ is of class $C^{r_1+2}$ jointly, so
$\mathcal K_{2,0}$ is of class $C^{r_2+6}$ jointly. There
are a neighbourhood\/ $\hat U$ of\/ $\mathsf eF_0$ in $Y$ and an interval $J\ni E_0$ such that
for $(\hat F,E)\in\hat U\times J$:
\begin{enumerate}[label=\textup{(\alph*)},leftmargin=*]
\item Lemma~\textup{\ref{lem:pb-elim}} applies to the frozen continuations\/
$\mathcal K_{1,\hat F,E}$ of the first chart and gives the first frozen graph
$\imath_{1,\hat F,E}$, its canonization $\Psi_{s;\hat F,E}$ and the restricted Hamiltonian
$\widehat{\mathcal H}_{1,\hat F,E}$, of class $C^{r_1+2}$ along smooth families;
$\Psi_{s;\hat F,E}(\overline{\mathbb W'})\subset\mathbb W^\circ$, and
$(\mathbb W',\hat J\cdot d\hat Y,d,\Xi_{1,\hat F,E}\circ\imath_{1,\hat F,E})$ is a restricted
chart of\/ $\Reg_{\hat F,E}$.
\item $\Xi_{2,\hat F,E}=\Xi_{1,\hat F,E}\circ\imath_{1,\hat F,E}\circ\Theta$ satisfies
\eqref{eq:ring-reduced} with the constant $c_1c_2$ and the Hamiltonian
\[
 \mathcal K_{2,\hat F,E}=\mathcal K_{2,0}+\frac{\kappa_2}{c_2}\,
 \bigl(\widehat{\mathcal H}_{1,\hat F,E}-\widehat{\mathcal H}_{1,0}\bigr)\circ\Theta ,
\]
and these Hamiltonians satisfy the hypotheses of Lemma~\textup{\ref{lem:pb-elim}} for the
second datum. The construction of Proposition~\textup{\ref{prop:ring-normal}}
\textup{(}or~\textup{\ref{prop:ring-family})} with the same extension and cut-off functions
gives a twist chart on the restricted chart $\Xi_{2,\hat F,E}$, and the assertions
\textup{(a)}--\textup{(e)} of Proposition~\textup{\ref{prop:pb-twist}} hold for it with $r_2$
in place of $r$, with ``a twist chart in $\Reg_{\hat F,E}$'' understood in the sense of
Section~\textup{\ref{ss:ring-restricted}}.
\item \emph{Locality.} All the objects of\/ \textup{(a)} and \textup{(b)} are determined by
the restriction of\/ $\mathcal K_{1,\hat F,E}$ to the reading region\/ $\mathsf R_1$ of the
first datum; those of the second level are determined, through
$\mathcal K_{2,\hat F,E}$, by the restriction of\/ $\widehat{\mathcal H}_{1,\hat F,E}$ to the
image under\/ $\Theta$ of the reading region\/ $\mathsf R_2$ of the second datum. Hence they
depend on $\hat F$ only through its restriction to the union of the segments over
$\Psi_1(\mathsf R_1)$.
\item \emph{Full stay.} Every solution of the system of\/ $\mathcal K_{1,\hat F,E}$ which is
defined for all $s$ and has values in the unmodified region\/ $\mathsf R_1^\circ$ lies on the
first frozen graph, and its coordinates on the graph form a solution of the system of\/
$\widehat{\mathcal H}_{1,\hat F,E}$. If these coordinates lie in\/ $\mathbb W'$ and\/ $\Theta$
is injective on a neighbourhood of\/ $\mathsf R_2^\circ$, and the solution has values in\/
$\Theta(\mathsf R_2^\circ)$, then the corresponding solution of the system of\/
$\mathcal K_{2,\hat F,E}$ lies on the second frozen graph, and in the tube it is the image of
a solution of the restricted system of the twist chart.
\end{enumerate}
\end{proposition}

The second datum, the frame\/ $\Theta$ and the reading region\/ $\mathsf R_2$ are fixed in
the coordinates $\hat w$ of the first graph, which change with $(\hat F,E)$; the reading
region of the nested construction in the physical space is the reading region of the first
chart, and inside the first graph the reading region of the second datum.

\begin{proof}
(a) By Lemma~\ref{lem:pb-frame}(b),(c), the frozen Hamiltonians $\mathcal K_{1,\hat F,E}$
satisfy the hypotheses of Lemma~\ref{lem:pb-elim}, which gives the first level and the
regularity. The map $(\hat F,E,s,\hat w)\mapsto\Psi_{s;\hat F,E}(\hat w)$ is regular, hence
continuous (Lemma~\ref{lem:rc-regular}(a)); since\/ $\overline{\mathbb W'}\times(\R/d\Z)$ is
compact modulo\/ $\Gamma$, the inclusion
$\Psi_{s;\hat F,E}(\overline{\mathbb W'})\subset\mathbb W^\circ$ persists for $(\hat F,E)$ near
the centre. The first frozen chart is injective, because\/ $\Psi_1$ is, and by
\eqref{eq:hyp-form}, applied to $\widetilde{\mathcal H}_{1,\hat F,E}$, which coincides with
$\mathcal K_{1,\hat F,E}$ at the points $\imath_{1,\hat F,E}(s,\hat w)$, $\hat w\in\mathbb W'$
(they lie over\/ $\mathbb W^\circ$ and have $|\zeta|\le\rho/2$),
\[
 (\Xi_{1,\hat F,E}\circ\imath_{1,\hat F,E})^*\lambda
 =c_1\bigl(\hat J\cdot d\hat Y-\widehat{\mathcal H}_{1,\hat F,E}\,ds\bigr)
 +\imath_{1,\hat F,E}^*\beta_1+d\bigl(c_1\mathfrak G_{1,\hat F,E}+R_1\circ
 \imath_{1,\hat F,E}\bigr).
\]
This is the structure of a restricted chart.

(b) Applying $\Theta^*$ and using $ds=\kappa_2\,ds'$ we get
$\Theta^*(\hat J\cdot d\hat Y-\widehat{\mathcal H}_1\,ds)=c_2(\vartheta_2-\mathcal K_2\,ds')
+\beta_2+dR_2$ with $c_2\mathcal K_2=k_\Theta+\kappa_2\widehat{\mathcal H}_1\circ\Theta$, which
gives \eqref{eq:ring-reduced} for $\Xi_{2,\hat F,E}$ and the formula for
$\mathcal K_{2,\hat F,E}$. The inequality $ds'(\Xi_{2,\hat F,E}^*X)>0$, in the sense of the
vector field which $\Xi_{2,\hat F,E}$ maps to $X$, follows from $\kappa_2>0$ and from the same
property of the restricted chart, where $ds(\cdot)>0$ because the field of the restricted
system has the component one along $\partial_s$. Hypothesis (i) of Lemma~\ref{lem:pb-elim}
for the second level: the difference $\widehat{\mathcal H}_{1,\hat F,E}-\widehat{\mathcal
H}_{1,0}$
is of class $C^{r_1+2}$ along smooth families by (a), and its composition with\/ $\Theta$ is
of class $C^{r_2+6}$, since $r_1+2\ge r_2+6$. Hypothesis (ii): the derivatives of this
difference of orders at most $r_2+6$ with respect to $(s,\hat w)$ are of class
$C^{r_1+2-r_2-6}\subset C^1$ along smooth families, because $r_1\ge r_2+5$; hence they are
regular maps, continuous by Lemma~\ref{lem:rc-regular}(a), and they tend to zero uniformly on
the closure of the image under\/ $\Theta$ of\/ $\mathbb D_2\times(\R/d_2\Z)$, which is compact
modulo\/ $\Gamma$ because\/ $\overline{\mathbb W'}$ is, as $(\hat F,E)$ tends to the centre;
the derivatives of\/ $\Theta$ are bounded, which gives (ii), and also the bounds in (i).
Lemma~\ref{lem:pb-elim} applies to the second datum; the
error of\/ $\mathcal K_{2,\hat F,E}$ in Proposition~\ref{prop:ring-normal} (or
Proposition~\ref{prop:ring-family}) stays below the threshold by \ref{O13}, and these
propositions hold for twist charts on restricted charts without changes
(Section~\ref{ss:ring-restricted}). The proof of Proposition~\ref{prop:pb-twist} applies with
Lemma~\ref{lem:pb-elim} for the second datum in place of the first.

(c) By Lemma~\ref{lem:pb-elim}(c) the first level is determined by $\mathcal K_1$ on\/
$\mathsf R_1$, and the second level by $\mathcal K_2$ on\/ $\mathsf R_2$, that is, by
$\widehat{\mathcal H}_1$ on\/ $\Theta(\mathsf R_2)$. The last assertion is
Lemma~\ref{lem:pb-frame}(d).

(d) By Lemma~\ref{lem:pb-elim}(d) the solution is a solution of the first cut-off system with
bounded $\zeta_1$; by Theorem~\ref{thm:graph}(b) and Lemma~\ref{lem:pb-reduced}(a) it lies on
the
first graph, and by Lemma~\ref{lem:pb-reduced}(c) its coordinates form a solution of the
system of
$\widehat{\mathcal H}_1$. Since\/ $\Theta$ is injective near\/ $\mathsf R_2^\circ$ and maps the
solutions of the system of\/ $\mathcal K_2$ to those of\/ $\widehat{\mathcal H}_1$
reparametrized by $s=\kappa_2s'+\kappa_2'$ (the identity of the forms in (b) and the argument
of Lemma~\ref{lem:ring-reduced}), the solution lifts to a solution of the system of\/
$\mathcal K_2$ with values in\/ $\mathsf R_2^\circ$; Proposition~\ref{prop:pb-twist}(d) for the
second level and \ref{T3r} give the rest.
\end{proof}

\subsection{Probes}\label{ss:pb-probes}
A probe changes the level function by a prescribed function in a small box. It is obtained
by a substitution into the momentum of the clock.

\begin{lemma}[substitution into the momentum of the clock]\label{lem:pb-realize}
Let\/ $\mathsf K$, $W_{\mathsf K}$, $\eta$, $\delta$ be as in
Lemma~\textup{\ref{lem:pb-level}},
let $O\subset\T^m\times\T\times\Int\Ball_*$ be open, $e_1>0$, and suppose that
$\overline O\times[E_0-e_1,E_0+e_1]$ is a compact subset of $W_{\mathsf K}$. Let
$\chi_2\in C^\infty(\R)$ be equal to one on $[-1,1]$ and to zero outside $(-2,2)$, let
$\eta'\in(0,\eta/4]$, the \emph{length} of the probe, and put
$\chi_{\mathrm p}(x,t,z,P)=\chi_2\bigl((P+h_{F_0}(x,t,z,E_0))/\eta'\bigr)$. For a
function $\tilde b$ of class $C^q$, $q\ge1$, on\/ $\T^m\times\T\times\R^m$ with compact support
in $O$ and for $|u|\le u_1=\eta'/(1+\sup|\tilde b|)$ let $\Delta_u$ be the function on\/
$\T^n\times\R^n$ which in the clock coordinates is
\[
 \Delta_u(x,t,z,P)=\mathbf H_{F_0}\bigl(x,t,z,P+u\,\chi_{\mathrm p}(x,t,z,P)\,\tilde b(x,t,z)\bigr)
 -\mathbf H_{F_0}(x,t,z,P)
\]
on the set of the points with $(x,t,z)\in O$ and\/ $|P+h_{F_0}(x,t,z,E_0)|<3\eta'$, and zero
elsewhere, and let
$\hat F_u=\mathsf eF_0+\Delta_u$.
\begin{enumerate}[label=\textup{(\alph*)},leftmargin=*]
\item $\Delta_u$ vanishes outside the compact set
\[
 \mathsf S_{\tilde b}=\bigl\{(x,t,z,P):\ (x,t,z)\in\operatorname{supp}\tilde b,\
 |P+h_{F_0}(x,t,z,E_0)|\le2\eta'\bigr\},
\]
which lies in the union of the segments over
$\operatorname{supp}\tilde b$ and in\/ $\T^n\times\mathcal U^\varrho$. Since $\eta'$ is
arbitrary in $(0,\eta/4]$, the set\/ $\mathsf S_{\tilde b}$ lies in any given neighbourhood
of the set of the level points $\ell_{E_0}(x,t,z)$, $(x,t,z)\in\operatorname{supp}\tilde b$,
if $\eta'$ is small enough. The map
$u\mapsto\hat F_u$ is a curve of class $C^\infty$ in the Banach space of the functions of class
$C^q$ with bounded derivatives, and in $Y$ if $q\ge b$. Its tangent at $u=0$ is
\[
 \hat P[\tilde b]=\partial_P\mathbf H_{F_0}\cdot\chi_{\mathrm p}\cdot\tilde b
 \quad\text{\textup{(}in the clock coordinates, zero outside\/ $\mathsf S_{\tilde
b}$\textup{)}},
\]
which is linear in $\tilde b$.
\item There are $u_0\in(0,u_1]$, depending on a bound for\/ $\|\tilde b\|_{C^1}$ and on
$\eta'$, and
$e_0\in(0,e_1]$, depending on $\eta'$, such that for\/ $|u|<u_0$ we have\/ $\|\hat F_u-\mathsf eF_0\|_{C^1}<\delta$
and
\[
 h_{\hat F_u}(x,t,z,E)=h_{F_0}(x,t,z,E)+u\,\tilde b(x,t,z)\qquad
 \text{for }(x,t,z,E)\in W_{\mathsf K},\ |E-E_0|<e_0 .
\]
In particular $h_{\hat F_u}=h_{F_0}$ at the points with $(x,t,z)\notin\operatorname{supp}
\tilde b$; at these points this holds for every application of
Lemma~\textup{\ref{lem:pb-level}} for which $\|\hat F_u-\mathsf eF_0\|_{C^1}$ is below its
number $\delta$, by its locality \textup{(e)}, because $\hat F_u=\mathsf eF_0$ on the
segments over these points.
\end{enumerate}
\end{lemma}

\begin{proof}
(a) If\/ $|P+h_{F_0}(E_0)|<3\eta'$ and\/ $|u|\le u_1$, then
$|P+u\chi_{\mathrm p}\tilde b+h_{F_0}(E_0)|<4\eta'\le\eta$, so the argument stays in the segment, where
$\mathbf H_{F_0}$ is analytic, since the segments lie in\/ $\mathcal N_*\subset D$
(Lemma~\ref{lem:pb-level}(a)). The function $\Delta_u$ vanishes where $\chi_{\mathrm p}\tilde b=0$, in
particular outside\/ $\mathsf S_{\tilde b}$, which is a compact subset of the open set on which
$\Delta_u$ is given by the formula; hence the extension by zero is of class $C^q$. On\/
$\mathsf S_{\tilde b}$ we have
$\mathsf eF_0=F_0$ (Lemma~\ref{lem:pb-level}(a)). The function
$\Phi(y,u)=\Delta_u(y)$ has continuous derivatives $\partial^j_u\partial^\beta_y\Phi$ for all
$j$
and\/ $|\beta|\le q$, since $\partial^j_u\Phi=\partial^j_P\mathbf H_{F_0}(x,t,z,P+u\chi_{\mathrm p}\tilde
b)
\,(\chi_{\mathrm p}\tilde b)^j$, and it vanishes for $y$ outside the compact set\/ $\mathsf S_{\tilde b}$.
By the uniform continuity of these derivatives on compact sets, the difference quotients
$h^{-1}(\partial^j_u\Phi(\cdot,u+h)-\partial^j_u\Phi(\cdot,u))$ converge to
$\partial^{j+1}_u\Phi(\cdot,u)$ in $C^q$; so $u\mapsto\Delta_u$ is a $C^\infty$ curve in $C^q$,
with the tangent $\partial_u\Phi(\cdot,0)=\partial_P\mathbf H_{F_0}\chi_{\mathrm p}\tilde b$.
As $\eta'$ decreases to zero, the compact sets\/ $\mathsf S_{\tilde b}$ decrease to the
compact set of the level points over $\operatorname{supp}\tilde b$; hence they lie in a given
neighbourhood of this set for small $\eta'$.

(b) We have\/ $\|\Delta_u\|_{C^1}\le C|u|$ with $C$ depending on\/ $\|\tilde b\|_{C^1}$ and
on $\eta'$, through the derivatives of\/ $\chi_{\mathrm p}$, so
$\|\hat F_u-\mathsf eF_0\|_{C^1}<\delta$ for small $u$, and Lemma~\ref{lem:pb-level}(a)
applies.
If $(x,t,z)\notin\operatorname{supp}\tilde b$, then $\hat F_u=\mathsf eF_0$ on the segment
over $(x,t,z)$, so $h_{\hat F_u}=h_{F_0}$ there. Let $(x,t,z)\in\operatorname{supp}\tilde b$
and
$P_*=-h_{F_0}(x,t,z,E)-u\tilde b(x,t,z)$. If\/ $|h_{F_0}(\cdot,E)-h_{F_0}(\cdot,E_0)|+
|u|\sup|\tilde b|\le\eta'$, which holds for $|E-E_0|<e_0$ and $|u|<u_0$ with small $e_0,u_0$,
then $\chi_{\mathrm p}(x,t,z,P_*)=1$, $P_*$ lies in the segment, and
$\mathbf H_{\hat F_u}(x,t,z,P_*)=\mathbf H_{F_0}(x,t,z,P_*+u\tilde b)=
\mathbf H_{F_0}(x,t,z,-h_{F_0}(x,t,z,E))=E$. By the uniqueness in
Lemma~\ref{lem:pb-level}(a), $h_{\hat F_u}=-P_*=h_{F_0}+u\tilde b$.
\end{proof}

\begin{lemma}[the probe lemma]\label{lem:pb-box}
Let $t_0<t_2<t_1$ and let $y_0(t)=(x_0(t),z_0(t))$, $t_0\le t\le t_1$, be a solution of the
reduced system of $h=h_{F_0}(\cdot,E_0)$ with values in\/ $\T^m\times\Int\Ball_*$, such that
the level points $\ell_{E_0}(x_0(t),t,z_0(t))$ lie in\/ $\T^n\times\mathcal U^\varrho$ and the
curve $t\mapsto(x_0(t),t\bmod1,z_0(t))$ is injective on $[t_0,t_1]$. Let\/ $\mathsf U$ be a
neighbourhood of the level point at the time $t_2$ in the phase space, and let\/ $\mathsf q$ be
a function of class $C^b$ on a neighbourhood of $y_0(t_1)$ in\/ $\T^m\times\R^m$. Then
there are an open set $O\ni(x_0(t_2),t_2,z_0(t_2))$, a neighbourhood $N_0$ of $y_0(t_0)$,
numbers $u_0,e_0>0$, a length $\eta'$ of the probe, and a function $\mathsf b$ of class $C^b$
with compact support in $O$,
depending linearly on\/ $\mathsf q$, such that the curve $u\mapsto\hat F_u$ of
Lemma~\textup{\ref{lem:pb-realize}} with $\tilde b=\mathsf b$ and this $\eta'$ has the
following properties.
\begin{enumerate}[label=\textup{(\alph*)},leftmargin=*]
\item It is a $C^\infty$ curve in $Y$ through\/ $\mathsf eF_0$; its tangent $\hat P_{\mathsf
q}$
depends linearly on\/ $\mathsf q$; $\hat F_u-\mathsf eF_0$ vanishes outside the compact set\/
$\mathsf S_{\mathsf b}$ of Lemma~\textup{\ref{lem:pb-realize}(a)}, which lies in\/
$\mathsf U\cap(\T^n\times\mathcal U^\varrho)$.
\item For\/ $|u|<u_0$ and\/ $|E-E_0|<e_0$,
$h_{\hat F_u}(\cdot,E)=h_{F_0}(\cdot,E)+u\,\mathsf b$ on the set $W_{\mathsf K,E}$ of the
proof. At the points outside $O$ the level function is not changed, also for every other
application of Lemma~\textup{\ref{lem:pb-level}} in which $\|\hat F_u-\mathsf eF_0\|_{C^1}$ is
below its number $\delta$ \textup{(}Lemma~\textup{\ref{lem:pb-realize}(b)}\textup{)}.
\item Let\/ $\Phi_{t,t'}$ be the transition maps of the reduced system of $h$. There is a
function $\psi_1\in C^\infty(\R)$ with $\int\psi_1=1$ and support in a short interval around
$t_2$ such that, near the arc of the times close to $t_2$,
$\mathsf b(x,t,z)=\psi_1(t)\,\mathsf q(\Phi_{t,t_1}(x,z))$, the time being lifted near $t_2$.
\item The transition maps $T_u$ from $\{t=t_0\}$ to $\{t=t_1\}$ of the reduced systems of
$(\hat F_u,E_0)$ are defined on $N_0$ for\/ $|u|<u_0$, are of class $C^{b-1}$ in $(u,w)$, and
\[
 \frac{\partial}{\partial u}\,T_u\Big|_{u=0}=X_{\mathsf q}\circ T_0\qquad\text{on }N_0 ,
\]
where $X_{\mathsf q}=(\partial_z\mathsf q,-\partial_x\mathsf q)$ is the Hamiltonian field of\/
$\mathsf q$ with respect to $dz\wedge dx$.
\end{enumerate}
\end{lemma}

\begin{proof}
Let $\mathsf K$ be the product of the arc $A=\{(x_0(t),t\bmod1,z_0(t)):t_0\le t\le t_1\}$ with
$[E_0-e_1,E_0+e_1]$, where $e_1$ is so small that Lemma~\ref{lem:pb-level} applies, and let
$W_{\mathsf K}$, $\eta$, $\delta$ be as in that lemma. Let $\delta_1>0$ be so small that
$[t_2-3\delta_1,t_2+3\delta_1]\subset(t_0,t_1)$, $6\delta_1<1$, and the level points of the
arc $A_2=\{(x_0(t),t\bmod1,z_0(t)):|t-t_2|\le\delta_1\}$ lie in\/ $\mathsf U$. The arc
$A'=\{(x_0(t),t\bmod1,z_0(t)):t\in[t_0,t_1],\ |t-t_2|\ge2\delta_1\}$ is compact and, by the
injectivity, disjoint from $A_2$. We choose an open neighbourhood $O$ of $A_2$ with the
following properties: $\overline O\times[E_0-e_1,E_0+e_1]$ is a compact subset of
$W_{\mathsf K}$; $\overline O\cap A'=\emptyset$; the level points $\ell_{E_0}(x,\tau,z)$ of
the points of\/ $\overline O$ lie in\/
$\mathsf U$; the clock coordinates $\tau$ of the points of $O$ lie in the arc
$(t_2-2\delta_1,t_2+2\delta_1)\bmod1$ of\/ $\T$, which is embedded, and we denote by $t$ the
lift of $\tau$ to this interval; and for $(x,\tau,z)\in O$ the point $\Phi_{t,t_1}(x,z)$ is
defined and lies in the domain of\/ $\mathsf q$. This is possible because
$\Phi_{t,t_1}(y_0(t))=y_0(t_1)$ and the transition maps depend continuously on the initial
data. Let $\psi_1\in C^\infty$ have its support in $(t_2-\delta_1,t_2+\delta_1)$ and
$\int\psi_1=1$, let $\chi_3\in C^\infty$ have compact support in $O$ and be equal to one on a
neighbourhood $O'$ of $A_2$, and put
\[
 \mathsf b(x,\tau,z)=\chi_3(x,\tau,z)\,\psi_1(t)\,\mathsf q\bigl(\Phi_{t,t_1}(x,z)\bigr)
 \quad\text{on }O,\qquad\mathsf b=0\quad\text{elsewhere}.
\]
Since $F_0$ is analytic, so are $h$ and the maps $\Phi_{t,t'}$; hence $\mathsf b$ is of class
$C^b$, with compact support in $O$, and linear in\/ $\mathsf q$. This gives (c) \textup{(}Figure~\ref{fig:probe}\textup{)}. Finally we
choose $\eta'\in(0,\eta/4]$ so small that the points $(x,\tau,z,P)$ with
$(x,\tau,z)\in\overline O$ and\/ $|P+h_{F_0}(x,\tau,z,E_0)|\le2\eta'$ lie in\/ $\mathsf U$;
this is possible because\/ $\overline O$ is compact and the level points over it lie in the
open set\/ $\mathsf U$. Then $\mathsf S_{\mathsf b}\subset\mathsf U$, and
Lemma~\ref{lem:pb-realize} with $\tilde b=\mathsf b$, this $\eta'$ and $q=b$ gives (a) and (b).

(d) The reduced system of $(\hat F_u,E_0)$ on $W_{\mathsf K,E_0}$ is the Hamiltonian system
of $h+u\,\mathsf b$ by (b), with a right-hand side of class $C^{b-1}$ in $(t,y,u)$. Let $N_0$
be so
small that for $w\in N_0$ the solution $y_w$ of the system of $h$ with $y_w(t_0)=w$ is defined
on $[t_0,t_1]$, the points $(y_w(t),t\bmod1)$ lie in $W_{\mathsf K,E_0}$, lie outside\/
$\overline O$ for\/ $|t-t_2|\ge2\delta_1$, and lie in $O'$ for\/ $|t-t_2|\le\delta_1$; this is
possible by the compactness of $A'$ and of $A_2$. Then $T_u$ is defined on $N_0$ for small
$u$ and is of class $C^{b-1}$ in $(u,w)$, and the variation $v(t)=\partial_uy_{w,u}(t)|_{u=0}$ of the
solutions satisfies $\dot v=DX_h(t,y_w)v+X_{\mathsf b(\cdot,t,\cdot)}(y_w)$, $v(t_0)=0$. By the
formula of the variation of constants,
\[
 \partial_uT_u(w)\big|_{u=0}=v(t_1)=\int_{t_0}^{t_1}D\Phi_{t,t_1}(y_w(t))\,
 X_{\mathsf b(\cdot,t,\cdot)}(y_w(t))\,dt .
\]
For\/ $|t-t_2|\ge2\delta_1$ the function $\mathsf b(\cdot,t\bmod1,\cdot)$ vanishes near
$y_w(t)$,
because $(y_w(t),t\bmod1)\notin\overline O$. For $\delta_1\le|t-t_2|<2\delta_1$ it vanishes on
the slice, because the lift of $t\bmod1$ in the definition of $\mathsf b$ is $t$ and
$\psi_1(t)=0$.
For\/ $|t-t_2|<\delta_1$, near $y_w(t)$ we have $\mathsf b(\cdot,t,\cdot)=\psi_1(t)\,\mathsf
q\circ
\Phi_{t,t_1}$, so by \eqref{eq:pb-natural} and the symplecticity of $\Phi_{t,t_1}$
\[
 D\Phi_{t,t_1}(y_w(t))\,X_{\mathsf b(\cdot,t,\cdot)}(y_w(t))=\psi_1(t)\,X_{\mathsf q}
 \bigl(\Phi_{t,t_1}(y_w(t))\bigr)=\psi_1(t)\,X_{\mathsf q}(T_0w) .
\]
Since $\int\psi_1=1$, the integral is $X_{\mathsf q}(T_0w)$.
\end{proof}

\input{figures/fig-probe}

The sign of the formula is reversed if the probe is placed after the section and the
transition maps are taken backwards: for the maps $T_u^{-1}$ from $\{t=t_1\}$ to $\{t=t_0\}$,
$\partial_uT^{-1}_u|_{u=0}=-DT_0^{-1}X_{\mathsf q}$; equivalently, with $\mathsf q$ placed on
the entrance section and $\mathsf b=-\psi_1(t)\,\mathsf q\circ\Phi_{t,t_0}$, the maps from
$\{t=t_1\}$ to $\{t=t_0\}$ satisfy the same formula with $X_{\mathsf q}$ at the exit. The proof
is the same.

\emph{The form used in Section~\ref{sec:periodic}.} Let $M$ be a clock chart of
Lemma~\ref{lem:pv-chart}, which is an integer clock chart, and suppose that the hypothesis
of Lemma~\ref{lem:level-F} with $r=0$ holds for it (condition \ref{O14}). Let $t_0<t_1<t_0+1$,
let the reduced solution with the value $\tilde y_0$ at $t_0$ be defined on $[t_0,t_1]$, with
level points in\/ $\T^n\times\mathcal U^\varrho$, let\/ $\mathcal N$ be a neighbourhood of
the orbit arc and\/ $\mathcal N_\circ$ its part over $(t_0,t_1)\bmod1$. Then the curve
$t\mapsto(x_0(t),t\bmod1,z_0(t))$ is injective, since $t_1-t_0<1$, and
Lemma~\ref{lem:pb-box}, applied with any $t_2\in(t_0,t_1)$ and with a neighbourhood\/
$\mathsf U\subset\mathcal N_\circ$ of the level point at $t_2$, gives a curve $\hat F_u$ in $Y$
with tangent linear in a polynomial\/ $\mathsf q$, with $\hat F_u-\mathsf eF_0$ vanishing
outside a compact subset of\/ $\mathcal N_\circ$ (the set\/ $\mathsf S_{\mathsf b}$ of
Lemma~\ref{lem:pb-realize}(a), which lies in\/ $\mathsf U$ by the choice of the length of the
probe), and with $\partial_uT^{\mathrm{tr}}_u|_{u=0}=X_{\mathsf q}\circ T^{\mathrm{tr}}_0$
near $\tilde y_0$, where $T^{\mathrm{tr}}_u$ are the transition maps of the reduced systems
of $(\hat F_u,E_0)$ from $t_0$ to $t_1$. This is the statement \ref{pv-PB}.

The transport between two sections transversal to the flow of a chart is symplectic.

\begin{lemma}[holonomy]\label{lem:pb-holonomy}
Let\/ $\mathcal K$ be a Hamiltonian of class $C^2$ on an open subset of\/
$\mathbb V\times\R$ \textup{(}the time lifted\textup{)}, $\mathcal X=\partial_s+X_{\mathcal
K}$,
$\omega_{\mathcal K}=d(\vartheta-\mathcal K\,ds)$. Let\/ $\mathcal S$, $\mathcal S'$ be
hypersurfaces of class $C^1$ transversal to $\mathcal X$, and let $\pi(z)=\Phi^{\tau(z)}(z)$ be
a map from an open subset of\/ $\mathcal S$ to\/ $\mathcal S'$ along the flow $\Phi^t$ of
$\mathcal X$, with $\tau$ of class $C^1$. Then the restrictions of\/ $\omega_{\mathcal K}$ to
$\mathcal S$ and\/ $\mathcal S'$ are symplectic and $\pi^*(\omega_{\mathcal K}|_{\mathcal S'})
=\omega_{\mathcal K}|_{\mathcal S}$. On a slice $\{s=s_0\}$ the restriction is $d\vartheta$.
\end{lemma}

\begin{proof}
The kernel of $\omega_{\mathcal K}$ is the line of $\mathcal X$ (proof of
Lemma~\ref{lem:ring-reduced}), which is transversal to the hypersurfaces; so the
restrictions are nondegenerate. Since $\iota_{\mathcal X}\omega_{\mathcal K}=0$ and
$d\omega_{\mathcal K}=0$, the Lie derivative of $\omega_{\mathcal K}$ along $\mathcal X$
vanishes and $(\Phi^t)^*\omega_{\mathcal K}=\omega_{\mathcal K}$. For a tangent vector $\xi$
of\/ $\mathcal S$ at $z$, $D\pi(z)\xi=D\Phi^{\tau(z)}(z)\xi+d\tau(\xi)\,\mathcal X(\pi(z))$,
and
the second term does not contribute to $\omega_{\mathcal K}$. On a slice $ds=0$.
\end{proof}

\begin{corollary}[probes in a frame]\label{cor:pb-chart-probe}
Let\/ $\Psi$ be a frame with a margin on\/ $\widetilde{\mathcal V}_0$, with the frozen
Hamiltonians $\mathcal K_{\hat F,E}$, let\/ $\mathsf S\subset\widetilde{\mathcal V}_0$
\textup{(}for instance the reading region of an elimination datum\textup{)}, and let
$\Psi_s=\Psi(\cdot,s\bmod d)$ on the lifted slices. Let $\tilde z_0(s)$, $s_0\le s\le s_1$,
be a solution of the system of\/ $\mathcal K_0$ in the lift of\/ $\widetilde{\mathcal V}_0$, such that
$s\mapsto\Psi(\tilde z_0(s),s\bmod d)$ is injective on $[s_0,s_1]$, and let
$s_2\in(s_0,s_1)$ with\/ $\Psi(\tilde z_0(s_2),s_2\bmod d)\notin\overline{\Psi(\mathsf S)}$.
Let\/ $\mathsf q$ be a function of class $C^b$ near the $(x,z)$-component $y_1$ of\/
$\Psi_{s_1}(\tilde z_0(s_1))$ and\/
$\mathsf U$ a
neighbourhood of the level point of\/ $\Psi(\tilde z_0(s_2),s_2\bmod d)$. Then the curve
$u\mapsto\hat F_u$ of Lemma~\textup{\ref{lem:pb-box}}, constructed for the solution
$y_0$ of the reduced system whose value at the time $t=\kappa s+\kappa_0$ is the
$(x,z)$-component of\/ $\Psi_s(\tilde z_0(s))$, with
$t_i=\kappa s_i+\kappa_0$, and with a neighbourhood of the level point which is contained
in\/ $\mathsf U$ and does not meet the union of the segments over\/
$\overline{\Psi(\mathsf S)}$ \textup{(}of the application of
Lemma~\textup{\ref{lem:pb-level}} to the frame\textup{)}, has the
following properties, for numbers $u_0$, $e_0$ which are possibly smaller than those of
Lemma~\textup{\ref{lem:pb-box}}.
\begin{enumerate}[label=\textup{(\alph*)},leftmargin=*]
\item $\mathcal K_{\hat F_u,E}=\mathcal K_{\mathsf eF_0,E}+u\,(\kappa/c)\,\mathsf b\circ\Psi$
on\/ $\widetilde{\mathcal V}_0$ for\/ $|u|<u_0$, $|E-E_0|<e_0$; in particular
$\mathcal K_{\hat F_u,E}=\mathcal K_{\mathsf eF_0,E}$ on\/ $\mathsf S$, and if\/ $\mathsf S$ is
the reading region of an elimination datum, the frozen objects of
Lemma~\textup{\ref{lem:pb-elim}} and of Proposition~\textup{\ref{prop:pb-twist}} for
$(\hat F_u,E)$ are those for $(\mathsf eF_0,E)$, for\/ $|u|$ so small that $\hat F_u\in\hat U$.
Moreover $\mathcal K_{\hat F_u,E}(v,s)=\mathcal K_{\mathsf eF_0,E}(v,s)$ at every point $(v,s)$
whose image\/ $\Xi_{\mathsf eF_0,E}(v,s)$ lies outside\/ $\mathsf U$, for $|E-E_0|$ small.
\item The transition maps $T^{\mathcal K}_u$ of the system of\/ $\mathcal K_{\hat F_u,E_0}$
from $\{s=s_0\}$ to $\{s=s_1\}$ are defined near $\tilde z_0(s_0)$ and
\[
 \frac{\partial}{\partial u}\,T^{\mathcal K}_u\Big|_{u=0}=X^{d\vartheta}_{\mathsf q'}\circ
 T^{\mathcal K}_0,\qquad\mathsf q'=c^{-1}\,\mathsf q\circ\Psi_{s_1} .
\]
\item Let\/ $\mathcal S_0$, $\mathcal S_1$ be hypersurfaces of class $C^1$ in the lifted domain
through $\tilde z_0(s_0)$ and $\tilde z_0(s_1)$, transversal to $\mathcal X_0$, and let\/
$\pi_u$ be the maps from\/ $\mathcal S_0$ to\/ $\mathcal S_1$ along the solutions of the system
of\/ $\mathcal K_{\hat F_u,E_0}$, near $\tilde z_0(s_0)$. If the probe is constructed for an
interval $[s_0',s_1']\subset(s_0,s_1)$ containing $s_2$ in place of $[s_0,s_1]$, then
\[
 \frac{\partial}{\partial u}\,\pi_u\Big|_{u=0}=X^{\omega}_{\mathsf q''}\circ\pi_0,\qquad
 \omega=d(\vartheta-\mathcal K_0\,ds)|_{\mathcal S_1},\quad
 \mathsf q''=c^{-1}\,\mathsf q\circ\Psi_{s_1'}\circ H_1 ,
\]
where $H_1$ is the map from\/ $\mathcal S_1$ to the slice $\{s=s_1'\}$ along the solutions of
the system of\/ $\mathcal K_0$.
\end{enumerate}
If\/ $b_\Psi\ge b+2$, every function\/ $\mathsf q'$ of class $C^b$ on a neighbourhood of
$\tilde z_0(s_1)$ in the slice is obtained in \textup{(b)}, from
$\mathsf q=c\,\mathsf q'\circ(\Psi_{s_1}|_{O_1})^{-1}$, where $O_1$ is a neighbourhood of
$\tilde z_0(s_1)$ on which\/ $\Psi_{s_1}$ is injective; similarly every function\/
$\mathsf q''$ of class $C^b$ on\/ $\mathcal S_1$ is obtained in \textup{(c)} if\/
$\mathcal S_1$ is of class $C^b$. With $b=20$ this holds for all the frames of
Remark~\textup{\ref{rem:pb-times}} \textup{(}Remark~\textup{\ref{rem:pb-classes})}.
\end{corollary}

\begin{proof}
By Lemma~\ref{lem:pb-frame}, $\Psi=\ell_{F_0,E_0}^{-1}\circ\Xi_0$, and by
Lemmas~\ref{lem:ring-reduced} and~\ref{lem:reduction}, $\Psi$ maps the solutions of the
system of\/ $\mathcal K_{\hat F,E}$ to the solutions of the reduced system of
$h_{\hat F}(\cdot,E)$, reparametrized by $t=\kappa s+\kappa_0$; in particular $y_0$ is a
solution, its level points lie in\/ $\T^n\times\mathcal U^\varrho$ by the margin, and the curve
of Lemma~\ref{lem:pb-box} is injective. The union of the segments over the compact set\/
$\overline{\Psi(\mathsf S)}\subset\mathsf K_\Psi$ is compact, and it does not contain the
level point of
$\Psi(\tilde z_0(s_2),s_2\bmod d)$, because segments over different points are disjoint; so
the neighbourhood required in the statement exists. The set\/ $\mathsf S_{\mathsf b}$ of
Lemma~\ref{lem:pb-box}(a) lies in it and contains the level points over
$\operatorname{supp}\mathsf b$, while the level points over $\Psi(\mathsf S)$ lie on the
segments over this set; hence $\operatorname{supp}\mathsf b\cap\Psi(\mathsf S)=\emptyset$.

The level function $h_{\hat F_u}$ in \eqref{eq:pb-frozen-K} is that of the application of
Lemma~\ref{lem:pb-level} to the frame, on\/ $\mathsf K_\Psi\times[E_0-e_1,E_0+e_1]$, while
Lemma~\ref{lem:pb-box}(b) concerns the application to the arc; we identify them. We decrease
$u_0$ and $e_0$ so that $\|\hat F_u-\mathsf eF_0\|_{C^1}$ is less than the number $\delta$ of
the frame, $|u|\sup|\mathsf b|$ is less than its number $\eta$, and $e_0\le e_1$. At a point
$\Psi(v,s)\in\operatorname{supp}\mathsf b$ the number $-h_{F_0}(\Psi(v,s),E)-u\,\mathsf
b(\Psi(v,s))$ is a zero of $P\mapsto\mathbf H_{\hat F_u}(\Psi(v,s),P)-E$ by
Lemma~\ref{lem:pb-box}(b), and it lies in the segment of the frame over this point; by the
uniqueness in Lemma~\ref{lem:pb-level}(a) it is $-h_{\hat F_u}(\Psi(v,s),E)$ for the frame. At
a point $\Psi(v,s)\notin\operatorname{supp}\mathsf b$ the frame's level function is not
changed, by Lemma~\ref{lem:pb-realize}(b). Hence
$h_{\hat F_u}(\Psi,E)=h_{F_0}(\Psi,E)+u\,\mathsf b\circ\Psi$ on\/ $\widetilde{\mathcal V}_0$,
and the formula of (a) follows from \eqref{eq:pb-frozen-K}. Since
$\operatorname{supp}\mathsf b\cap\Psi(\mathsf S)=\emptyset$, it gives
$\mathcal K_{\hat F_u,E}=\mathcal K_{\mathsf eF_0,E}$ on\/ $\mathsf S$, and the assertion on
the frozen objects follows from Lemma~\ref{lem:pb-elim}(c) and
Proposition~\ref{prop:pb-twist}(c). Finally, if\/
$\Psi(v,s)\in\operatorname{supp}\mathsf b$, then $\Xi_{\mathsf eF_0,E}(v,s)$, which has the
momentum $-h_{F_0}(\Psi(v,s),E)$, lies in\/ $\mathsf S_{\mathsf b}$ for $|E-E_0|$ small,
hence in\/ $\mathsf U$; this gives the assertion of (a) on the points whose images lie
outside\/ $\mathsf U$.

(b) By \eqref{eq:pb-frame}, $\Psi_s^*(dz\wedge dx)=c\,d\vartheta$ on every slice, because
$\beta$ is closed, and $\Psi_s$ is a local diffeomorphism of the slice onto an open subset of
$\{t=\kappa s+\kappa_0\}$. Near $\tilde z_0(s_0)$,
$T_u\circ\Psi_{s_0}=\Psi_{s_1}\circ T^{\mathcal K}_u$, where $T_u$ are the maps of
Lemma~\ref{lem:pb-box}(d). Differentiating at $u=0$ and using \eqref{eq:pb-natural} for
$\phi=\Psi_{s_1}$, $\omega_1=c\,d\vartheta$, $\omega_2=dz\wedge dx$, we get
\[
 D\Psi_{s_1}\,\partial_uT^{\mathcal K}_u|_{u=0}=X_{\mathsf q}\circ\Psi_{s_1}\circ
 T^{\mathcal K}_0=D\Psi_{s_1}\,X^{c\,d\vartheta}_{\mathsf q\circ\Psi_{s_1}}\circ T^{\mathcal
K}_0,
\]
and $X^{c\,d\vartheta}_f=X^{d\vartheta}_{f/c}$.

(c) Let $H_0$ be the map from\/ $\mathcal S_0$ to the slice $\{s=s_0'\}$ along the solutions
of the system of\/ $\mathcal K_0$. Near the arcs of\/ $\tilde z_0$ between\/ $\mathcal S_0$
and $\{s=s_0'\}$ and between $\{s=s_1'\}$ and\/ $\mathcal S_1$ the Hamiltonians
$\mathcal K_{\hat F_u,E_0}$ and\/ $\mathcal K_0$ coincide, because these arcs avoid the
preimage of\/ $\operatorname{supp}\mathsf b$ by the injectivity, if the neighbourhoods are
small.
Hence $\pi_u=H_1^{-1}\circ T^{\mathcal K}_u\circ H_0$, where $T^{\mathcal K}_u$ are the maps
of (b) for $[s_0',s_1']$, and by (b), Lemma~\ref{lem:pb-holonomy} and \eqref{eq:pb-natural}
for $\phi=H_1^{-1}$,
$\partial_u\pi_u|_{u=0}=DH_1^{-1}X^{d\vartheta}_{\mathsf q'}\circ T^{\mathcal K}_0\circ H_0
=X^\omega_{\mathsf q'\circ H_1}\circ\pi_0$ with $\mathsf q'=c^{-1}\mathsf q\circ\Psi_{s_1'}$.
The assertion on the jets follows from the inverse function theorem.
\end{proof}

\emph{Probes on a first graph.} For a twist chart on a restricted chart the probes must not
change the first graph, which is not a local object: a change of the Hamiltonian of the first
chart near a point changes the graph along the whole orbits through this point. The first
graph is kept by probes whose Hamiltonian field is tangent to it.

\begin{lemma}[probes on a first graph]\label{lem:pb-normal}
In the situation of Proposition~\textup{\ref{prop:pb-nested}} suppose in addition that the
first datum satisfies at the centre:
\begin{enumerate}[label=\textup{(H)},leftmargin=*]
\item\label{pb-H} $r_1^c\ge b-1$; the functions $\widetilde N_1$, $\widetilde G_{1,0}$ of its
extended Hamiltonian are of class $C^{b+5}$ in all the variables, with bounded derivatives of
orders at most $b+5$; and\/ $\Psi_1$ is of class $C^b$ on\/ $\widetilde{\mathcal V}_{1,0}$.
\end{enumerate}
Let $\imath=\imath_{1,0}$ be the first graph at the centre, $G_s=\{\imath(s,\hat w)\}$ its
slices, which are symplectic
submanifolds of\/ $(\mathbb V_1,d\vartheta_1)$, and $N_p=(T_pG_s)^{d\vartheta_1}$ their
symplectic normal spaces. Let $\mathsf g(s,\hat w)$ be a function of class $C^{q_g}$,
$q_g\ge4$, of
period $d$ in $s$, invariant under\/ $\Gamma$, with compact support \textup{(}modulo\/
$\Gamma$\textup{)} in the set of the points with $\hat w\in\mathbb W'$. Let $q=\min(q_g,b)$.
\begin{enumerate}[label=\textup{(\alph*)},leftmargin=*]
\item There is a function $B$ of class $C^q$ on\/ $\widetilde{\mathcal V}_{1,0}$, with compact
support in an arbitrarily small neighbourhood of\/ $\imath(\operatorname{supp}\mathsf g)$,
such that
\[
 B\circ\imath=\mathsf g,\qquad dB_p(\nu)=0\quad\text{for }p\in G_s,\ \nu\in N_p ,
\]
the differential being taken in the space variables.
\item The Hamiltonian field $X_B$ of $B(\cdot,s)$ with respect to $d\vartheta_1$ is tangent to
the slices $G_s$, and $X_B(\imath(s,\hat w))=D_{\hat w}\imath(s,\hat w)\,
X^{d\hat J\wedge d\hat Y}_{\mathsf g(s,\cdot)}(\hat w)$.
\item For\/ $|u|$ small, the first cut-off system of the Hamiltonian
$\widetilde{\mathcal H}_{1,0}+uB$, which is the frozen extension
\eqref{eq:pb-extension} of\/ $\mathcal K_{1,0}+uB$, satisfies \ref{N1}--\ref{N3} with $k=1$;
its invariant graph is the graph\/ $\mathsf Z_{1,0}$ of the centre, the canonization and the
function\/ $\mathfrak G$ of Step~\textup{4} of the proof of Theorem~\textup{\ref{thm:hyp}} are
those of the centre, and the restricted Hamiltonian is exactly
$\widehat{\mathcal H}_{1,0}+u\,\mathsf g$. Consequently the Hamiltonian of the second level is
$\mathcal K_{2,0}+u\,(\kappa_2/c_2)\,\mathsf g\circ\Theta$.
\item Let $\tilde b=(c_1/\kappa_1)\,B\circ\Psi_1^{-1}$ on\/ $\Psi_1(\widetilde{\mathcal
V}_{1,0})$,
extended by zero, where $c_1$, $\kappa_1$ are the constants of the frame\/ $\Psi_1$. The curve
$u\mapsto\hat F_u$ of Lemma~\textup{\ref{lem:pb-realize}} with this $\tilde b$, formed with
the application of Lemma~\textup{\ref{lem:pb-level}} to the set\/
$\mathsf K_{\Psi_1}\times[E_0-e_1,E_0+e_1]$ of the frame \textup{(}Section~\textup{\ref{ss:pb-frames}}\textup{)}
and with a length $\eta'$ of the probe, is a
$C^\infty$
curve in the space of the functions of class $C^q$ with bounded derivatives, and for small
$|u|$ the frozen continuation of the first chart for $(\hat F_u,E_0)$, defined by
\eqref{eq:pb-frozen-K}, has the Hamiltonian $\mathcal K_{1,0}+uB$. The function
$\hat F_u-\mathsf eF_0$ vanishes outside the set\/ $\mathsf S_{\tilde b}$ of
Lemma~\textup{\ref{lem:pb-realize}(a)}, the union of the parts of length $4\eta'$ of the
segments over $\Psi_1(\operatorname{supp}B)$; this set lies in any prescribed neighbourhood
of the image under\/ $\Xi_{1,0}$ of\/ $\imath(\operatorname{supp}\mathsf g)$ if $B$ and then
$\eta'$ are chosen accordingly. If\/
$q_g\ge b$, then $q=b$, the curve lies in $Y$, and for small\/ $|u|$ it lies in the
neighbourhood\/ $\hat U$ of Proposition~\textup{\ref{prop:pb-nested}}; along it the first
frozen
graph and its canonization are those of the centre,
$\widehat{\mathcal H}_{1,\hat F_u,E_0}=\widehat{\mathcal H}_{1,0}+u\,\mathsf g$, and
$\mathcal K_{2,\hat F_u,E_0}=\mathcal K_{2,0}+u\,(\kappa_2/c_2)\,\mathsf g\circ\Theta$.
\item \emph{Probes of the second level.} Let $T^{(1)}_{s,s'}$ be the transition maps of the
system of\/ $\widehat{\mathcal H}_{1,0}$ with respect to $d\hat J\wedge d\hat Y$, the time
being lifted. Let $\hat w_0(s)$, $s_0\le s\le s_1$, be a solution of this system with values
in\/ $\mathbb W'$ such that $s\mapsto(\hat w_0(s),s\bmod d)$ is injective, let
$s_2\in(s_0,s_1)$ with $(\hat w_0(s_2),s_2\bmod d)\notin\overline{\Theta(\mathsf R_2)}$, let\/
$\mathsf q$ be a function of class $C^b$ near $\hat w_0(s_1)$, and let\/ $\mathsf U_1$ be a
neighbourhood of $(\hat w_0(s_2),s_2\bmod d)$. Then there is a function\/ $\mathsf g$ of class
$C^b$ with compact support in\/ $\mathsf U_1\setminus\overline{\Theta(\mathsf R_2)}$, depending
linearly on\/ $\mathsf q$, with $\mathsf g(s,\hat w)=\psi_1(s)\,\mathsf q(T^{(1)}_{s,s_1}(\hat
w))$
near the arc of the times close to $s_2$, where $\int\psi_1=1$, such that along the curve of
\textup{(d)}:
\begin{enumerate}[label=\textup{(e\arabic*)},leftmargin=*]
\item the transition maps $T^{(1)}_u$ from $s_0$ to $s_1$ of the system of\/
$\widehat{\mathcal H}_{1,0}+u\,\mathsf g$ satisfy
$\partial_uT^{(1)}_u|_{u=0}=X^{d\hat J\wedge d\hat Y}_{\mathsf q}\circ T^{(1)}_0$ near
$\hat w_0(s_0)$;
\item $\mathcal K_{2,\hat F_u,E_0}=\mathcal K_{2,0}$ on the reading region\/ $\mathsf R_2$, so
the frozen objects of the second level \textup{(}graph, fibres, restricted flow,
step\textup{)} and the first graph for $(\hat F_u,E_0)$ are those of the centre;
\item if $v_0(s')$ is a solution of the system of\/ $\mathcal K_{2,0}$ with
$\Theta(v_0(s'),s')=(\hat w_0(s),s)$, $s=\kappa_2s'+\kappa_2'$, then the transition maps of the
system of\/ $\mathcal K_{2,\hat F_u,E_0}$ from $s'_0$ to $s'_1$, $s_i=\kappa_2s'_i+\kappa_2'$,
satisfy $\partial_u(\cdot)|_{u=0}=X^{d\vartheta_2}_{\mathsf q'}\circ(\cdot)|_{u=0}$ near
$v_0(s'_0)$, with $\mathsf q'=c_2^{-1}\,\mathsf q\circ\Theta_{s'_1}$; if\/ $\Theta$ is of class
$C^b$, every function\/ $\mathsf q'$ of class $C^b$ on the slice near $v_0(s_1')$ is obtained
in this way.
\end{enumerate}
\end{enumerate}
\end{lemma}

\begin{proof}
We use linear coordinates $v=(w,\zeta_1)$ on a lift of\/ $\mathbb V_1$; in them
$\omega=d\vartheta_1=dJ\wedge dY+dP_1\wedge dx_1$ has constant coefficients. The map
$\imath(s,\hat w)=(\Psi_{s;0}(\hat w),\mathsf Z_{1,0}(s,\Psi_{s;0}(\hat w)))$ is of class
$C^{b+1}$ in $(s,\hat w)$, and $\widehat{\mathcal H}_{1,0}-\mathsf h_1$ is of class $C^{b+1}$:
by \ref{pb-H} the extended Hamiltonian of the centre satisfies \ref{P1}--\ref{P3} with the
order
$r'=b-1\le r_1^c$ and \ref{pb-ND}, so Lemma~\ref{lem:pb-param}(b), without parameters and with
the order $r'$, applies, and by Lemma~\ref{lem:pb-reduced}(e) its objects are those of the
centre. Each $G_s$ is a
graph over the space of $w$. By \eqref{eq:hyp-form}, restricted to a slice,
$\imath(s,\cdot)^*\omega=d\hat J\wedge d\hat Y$; so the slices are symplectic and
$\R^{2m}=T_pG_s\oplus N_p$.

(a) Let $e_j=\partial_{\hat w_j}\imath$, $1\le j\le2q$, and $\Omega_{ij}=\omega(e_i,e_j)$, the
constant matrix of $d\hat J\wedge d\hat Y$. The projection onto $T_pG_s$ along $N_p$ is
$\pi_T\xi=\sum_{i,j}e_i\,(\Omega^{-1})_{ij}\,\omega(e_j,\xi)$, and $\pi_N=\id-\pi_T$; both are
of class $C^b$ in $(s,\hat w)$. Let $n_k=\pi_N(\partial/\partial\zeta_{1,k})$,
$1\le k\le2(m-q)$. These vectors form a basis of $N_p$: if a combination of the vectors
$\partial/\partial\zeta_{1,k}$ lay in $T_pG_s$, it would vanish, because $G_s$ is a graph over
the space of $w$; and $\dim N_p=2(m-q)$. Put
\[
 \Phi(s,\hat w,y)=\imath(s,\hat w)+\sum_ky_k\,n_k(s,\hat w),\qquad y\in\R^{2(m-q)} .
\]
At $y=0$ the derivative of $(s,\hat w,y)\mapsto(\Phi,s)$ is invertible, since $(e_j,n_k)$ is
a basis. Let $K_b$ be a compact neighbourhood of\/ $\operatorname{supp}\mathsf g$ modulo the
translations. The map $(s,\hat w)\mapsto(\imath(s,\hat w),s)$ is injective; by the inverse
function theorem and a standard compactness argument there is $\delta_1>0$ such that
$(s,\hat w,y)\mapsto(\Phi(s,\hat w,y),s)$ is a diffeomorphism of class $C^b$ of a
neighbourhood of\/ $K_b\times\{|y|\le\delta_1\}$ onto an open set (if two sequences of points
with $|y|\to0$ had the same images, their limits would have the same image under $\imath$, and
the local injectivity at the common limit would be violated). Let $\chi_4\in C^\infty(\R)$ be
equal to one on $[0,\frac13]$ and to zero on $[\frac23,\infty)$, and put
\[
 B\bigl(\Phi(s,\hat w,y),s\bigr)=\mathsf g(s,\hat w)\,\chi_4(|y|/\delta_1),\qquad B=0\
\text{elsewhere}.
\]
Then $B$ is of class $C^q$, its support lies in the image of $\operatorname{supp}\mathsf
g\times
\{|y|\le\frac23\delta_1\}$, $B\circ\imath=\mathsf g$, and for $\nu=\sum_kc_kn_k\in N_p$,
$p=\imath(s,\hat w)$, we have
$dB_p(\nu)=\partial_y\bigl(\mathsf g\,\chi_4(|y|/\delta_1)\bigr)|_{y=0}c=0$,
since $\chi_4(|y|/\delta_1)=1$ near $y=0$. For small $\delta_1$ the support lies in a given
neighbourhood of\/ $\imath(\operatorname{supp}\mathsf g)$; we take it inside the set where
$\chi=1$
and\/ $|\zeta_1|<\rho$, which contains $\imath(\operatorname{supp}\mathsf g)$ because
$\Psi_{s;0}(\mathbb W')\subset\mathbb W^\circ$ and\/ $|\mathsf Z_{1,0}|\le\rho/2$.

(b) For $\nu\in N_p$, $\omega(X_B,\nu)=-dB(\nu)=0$, so $X_B\in N_p^\omega=T_pG_s$. For
$\eta\in\R^{2q}$, with $X_{\mathsf g}=X^{d\hat J\wedge d\hat Y}_{\mathsf g}$,
\[
 \omega(X_B,D_{\hat w}\imath\,\eta)=-d_{\hat w}\mathsf g(\eta)=(d\hat J\wedge d\hat
Y)(X_{\mathsf g},\eta)
 =\omega(D_{\hat w}\imath\,X_{\mathsf g},D_{\hat w}\imath\,\eta),
\]
and $\omega$ is nondegenerate on $T_pG_s$.

(c) Since $\chi=1$ on the support of $B$, the frozen extension of\/ $\mathcal K_{1,0}+uB$ is
$\widetilde{\mathcal H}_{1,0}+uB$, and on the support $\varphi(|\zeta_1|/\rho)=1$, so its
cut-off system is that of\/ $\widetilde{\mathcal H}_{1,0}$ plus $u\,X_B$. Its right-hand side
is of class $C^{q-1}\subset C^3$, and the norm of its derivative differs from that of the
centre
by at most $C|u|\,\|B\|_{C^2}$; the norm of the derivative at the centre is at most
$\epsilon_0(r_1^c+3)<\epsilon_0(1)$
(Lemma~\ref{lem:pb-reduced}(a)). So \ref{N1}--\ref{N3} hold with $k=1$ for small $|u|$,
with the same $M$, $\mu$. The graph $\mathcal G=\{\zeta_1=\mathsf Z_{1,0}(s,w)\}$ is a closed
submanifold of class $C^1$ of the extended phase space, invariant under the cut-off system of
the centre, whose field is therefore tangent to it; by (b) the field $u\,X_B$ is tangent to
it as well. Let $p\in\mathcal G$ at the time $s_0$. The $w$-component of the new field,
restricted to $\mathcal G$, is a continuous function $W(s,w)$; a solution $w(s)$ of $\dot w=W$
through $p$ exists by Peano's theorem, and $s\mapsto(w(s),\mathsf Z_{1,0}(s,w(s)))$ is a
solution of the new cut-off system, by the tangency. By the uniqueness of the solutions of
the latter, the solution through $p$ stays on\/ $\mathcal G$ as long as $w(s)$ is defined, and
the set of the times at which it lies on the closed set\/ $\mathcal G$ is open and closed.
Hence every solution of the new cut-off system through a point of\/ $\mathcal G$ lies on\/
$\mathcal G$ and has\/ $|\zeta_1|\le\rho/2$. By Theorem~\ref{thm:graph}(b) these solutions lie
on the invariant graph of the new system; since both graphs are graphs over all $(s,w)$, they
coincide. The construction of Step~4 of the proof of Theorem~\ref{thm:hyp} uses only the graph,
the function $\mathsf h$ and the forms $J\cdot dY$, $P_1\cdot dx_1$; so the fields\/
$\mathsf X_\tau$, their flows, the functions $b_\tau$, the canonization and\/ $\mathfrak G$ are
those of the centre. The function $Q$ of Step~4 becomes
$Q+u\,B(s,w,\mathsf Z_{1,0}(s,w))$, hence
$\widehat{\mathcal H}_u=\widehat{\mathcal H}_{1,0}+u\,B\circ\imath=\widehat{\mathcal
H}_{1,0}+u\mathsf g$,
and \eqref{eq:hyp-form} holds with this Hamiltonian. The formula for the second level is that
of Proposition~\ref{prop:pb-nested}(b).

(d) The frame\/ $\Psi_1$ is injective on\/ $\widetilde{\mathcal V}_{1,0}$, so
$\tilde b\circ\Psi_1=(c_1/\kappa_1)B$ there, and $\tilde b$ is of class $C^q$ with compact
support in\/ $\Psi_1(\widetilde{\mathcal V}_{1,0})\subset\mathsf K_{\Psi_1}$, whose segments
lie in\/ $\T^n\times\mathcal U^\varrho$. Lemma~\ref{lem:pb-realize} gives the curve and
$h_{\hat F_u}(\cdot,E_0)=h_{F_0}(\cdot,E_0)+u\tilde b$; by \eqref{eq:pb-frozen-K}, which holds
for functions of class $C^q$, $q\ge2$, close to\/ $\mathsf eF_0$ in $C^1$
(Lemma~\ref{lem:pb-frame}(b)), the Hamiltonian of the first frozen chart is
$\mathcal K_{1,0}+(\kappa_1/c_1)u\,\tilde b\circ\Psi_1=\mathcal K_{1,0}+uB$. The support of
$\hat F_u-\mathsf eF_0$ is that of Lemma~\ref{lem:pb-realize}(a). By (a) the set
$\operatorname{supp}B$ lies in a small neighbourhood of\/ $\imath(\operatorname{supp}\mathsf g)$,
so the level points over $\Psi_1(\operatorname{supp}B)$, which are the points of\/
$\Xi_{1,0}(\operatorname{supp}B)$, lie in a given neighbourhood of\/
$\Xi_{1,0}(\imath(\operatorname{supp}\mathsf g))$; then, by Lemma~\ref{lem:pb-realize}(a), so
does\/ $\mathsf S_{\tilde b}$ for a small length $\eta'$. If $q_g\ge b$,
then
$\tilde b$ is of class $C^b$, since\/ $\Psi_1$ is, the curve lies in $Y$ and in\/ $\hat U$ for
small $u$, and the frozen extension of the first level of Proposition~\ref{prop:pb-nested} for
$(\hat F_u,E_0)$ is\/ $\widetilde{\mathcal H}_{1,0}+uB$, because $\chi_1=1$ on the support of
$B$; its objects are those of (c), by the uniqueness of the graph of the cut-off system
(Lemma~\ref{lem:pb-reduced}(a)). The formula for $\mathcal K_2$ is that of
Proposition~\ref{prop:pb-nested}(b).

(e) We repeat the construction of the proof of Lemma~\ref{lem:pb-box} with the clock
replaced by the time $s$ of the restricted chart, the reduced system by the system of\/
$\widehat{\mathcal H}_{1,0}$ on $(\mathbb W'/\Gamma)\times\R$, and the period one by the period
$d$: we choose $\delta_1$ with $6\delta_1<d$, the arcs $A_2$ \textup{(}times
$|s-s_2|\le\delta_1$\textup{)} and $A'$ \textup{(}times $|s-s_2|\ge2\delta_1$\textup{)}, which
are disjoint by the injectivity, and an open neighbourhood $O$ of $A_2$ with compact closure
in\/ $\mathsf U_1\setminus\overline{\Theta(\mathsf R_2)}$, disjoint from $A'$, whose times lie
in
an arc of length $4\delta_1$ of\/ $\R/d\Z$, such that $T^{(1)}_{s,s_1}$ is defined on $O$ with
values in the domain of\/ $\mathsf q$; then $\mathsf g=\chi_3\,\psi_1(s)\,\mathsf q\circ
T^{(1)}_{s,s_1}$, with $\chi_3$ and $\psi_1$ as there. The restricted Hamiltonian is of
class $C^{b+1}$, so its field and its transition maps are of class $C^b$
\cite[Chapter~V]{Hartman02}, and\/ $\mathsf g$ is of class $C^b$. (e1) The system of\/
$\widehat{\mathcal H}_{1,0}+u\mathsf g$ is Hamiltonian with respect to $d\hat J\wedge d\hat Y$,
its transition maps preserve this form, and the computation of the proof of
Lemma~\ref{lem:pb-box}(d), with \eqref{eq:pb-natural}, gives (e1). (e2) By (d),
$\mathcal K_{2,\hat F_u,E_0}-\mathcal K_{2,0}=u(\kappa_2/c_2)\,\mathsf g\circ\Theta$, which
vanishes on\/ $\mathsf R_2$ because $\operatorname{supp}\mathsf g$ does not meet
$\Theta(\mathsf R_2)$; Lemma~\ref{lem:pb-elim}(c) for the second datum and (c) give (e2).
(e3) By the identity of the forms in the proof of Proposition~\ref{prop:pb-nested}(b),
$\Theta_{s'}^*(d\hat J\wedge d\hat Y)=c_2\,d\vartheta_2$ on the slices, since $\beta_2$ is
closed, and\/ $\Theta$ maps the solutions of the system of\/ $\mathcal K_{2,\hat F_u,E_0}$ to
those of\/ $\widehat{\mathcal H}_{1,0}+u\mathsf g$, reparametrized by $s=\kappa_2s'+\kappa_2'$.
The argument of the proof of Corollary~\ref{cor:pb-chart-probe}(b) gives (e3); the last
assertion holds with $\mathsf q=c_2\,\mathsf q'\circ
\Theta_{s'_1}^{-1}$ locally.
\end{proof}

\begin{remark}[the choice of the orders]\label{rem:pb-orders}
The function $B$ cannot be smoother than the first graph at the centre, because its
differential must vanish on the symplectic normal spaces of the graph; so the probes of
Lemma~\ref{lem:pb-normal} lie in $Y$ only if the first graph at the centre is of class
$C^{b+1}$. If the frozen continuation were carried out in the order $r_c$ of the
construction, it would need $b\ge r_c+6$, while the graph is guaranteed only of class
$C^{r_c+2}$; this is incompatible. The reduced orders remove the conflict. The frozen
continuations need only $b\ge r+7$ (Definition~\ref{def:pb-datum}; one derivative is lost
in the estimate of Lemma~\ref{lem:pb-frame}(c)), with $r=6$ for the twist,
fold and second-level charts, which gives the six space derivatives of
Proposition~\ref{prop:pb-twist}(b), and $r_1=12$ for the first eliminations, so that
$r_1\ge r_2+5$ in Proposition~\ref{prop:pb-nested}; this gives $b\ge19$. The probes on a
first graph need the first graph at the centre of class $C^{b+1}$, which follows from the
order of the construction at the centre, $r_1^c\ge b-1$, and from the joint smoothness of
class $C^{b+5}$ of the data of the centre (hypothesis \ref{pb-H}); these are available, since
$r_1^c\ge k_{\mathrm K}+6=143$ and the classes of Remark~\ref{rem:pb-classes} exceed $C^{140}$.
The choice $b=20$ satisfies all these conditions. The objects at the centre are those of
Parts~VI and~VII, because the cut-off system of the centre is used
(Lemma~\ref{lem:pb-reduced}(e)).
\end{remark}

\subsection{Capture}\label{ss:pb-capture}
The following two statements compare, for one system near the centre, invariant sets and
asymptotic orbits of the flow with the frozen graph and the frozen fibres. They are the
uniqueness properties used in Section~\ref{sec:covering}. Throughout, an elimination datum
on the frozen continuation of a frame\/ $\Psi$ is given, and $\hat U$, $J$ are as in
Lemma~\ref{lem:pb-elim}; the statements about twist charts hold also for the fold charts
and for the charts of the families of Proposition~\ref{prop:pb-twist}\,(e), with the
corresponding sets: for a family the frame is $\Psi\circ(\Phi\times\id)$, which is injective
wherever\/ $\Psi$ is \textup{(}Remark~\ref{rem:pb-times}\,(6)\textup{)}, and the sets are the
images under $\Phi\times\id$ of those of the coordinates of Lemma~\ref{lem:ring-floquet}; for a
fold chart the frame is injective on the part of its domain where $|x|<\frac12$
\textup{(}Lemma~\ref{lem:fc-average}(b)\textup{)}, which contains the closure of the
unmodified region, since $\rho\le\rho_1\le\frac13$. For a twist chart of Proposition~\ref{prop:pb-twist} the unmodified
region is $\mathsf R^\circ=\{J\in\mathsf P_1',\ |\zeta|\le\rho\}\times(\R/d\Z)$.

\begin{lemma}[capture of invariant sets]\label{lem:pb-ring}
Let $(\hat F,E)\in\hat U\times J$.
\begin{enumerate}[label=\textup{(\alph*)},leftmargin=*]
\item Every solution $\tilde z(s)$, $s\in\R$, of the system of\/ $\mathcal K_{\hat F,E}$ in the
lifted domain with values in\/ $\mathsf R^\circ$ \textup{(}modulo $T_d$\textup{)} lies on the
frozen graph\/ $\{\zeta=\mathsf Z_{\hat F,E}(s,w)\}$, and its coordinates
$\hat w(s)=\Psi^{-1}_{s;\hat F,E}(w(s))$ form a solution of the system of\/
$\widehat{\mathcal H}_{\hat F,E}$. For a twist chart, if moreover $\tilde z(s)\in
\mathcal N_{\hat F,E}$ for all $s$, then $\tilde z(s)=\imath_{\hat F,E}(s,x(s))$ for a solution
$x(s)$ of the restricted system with values in\/ $\T\times\mathsf P$.
\item Suppose that\/ $\Psi$ is injective on an open subset\/ $\widetilde{\mathcal V}_0'$ of\/
$\widetilde{\mathcal V}_0$ which contains the closure of\/ $\mathsf R^\circ$, for instance on\/
$\widetilde{\mathcal V}_0$. Let $F$ be in the
sector, $\mathsf eF\in\hat U$, $E\in J$, and let\/ $\mathsf A\subset\Lambda_{F,E}$ be a set
which is invariant under the flow $\phi^t$ of $H+F$ and contained in\/
$\Xi_{\mathsf eF,E}(\mathsf R^\circ)$. Then every orbit in\/ $\mathsf A$ is the image under\/
$\Xi_{\mathsf eF,E}$ of a solution as in \textup{(a)}; in particular\/ $\mathsf A$ is contained
in the image of the frozen graph, and if\/ $\mathsf A\subset\Xi_{\mathsf eF,E}
(\mathcal N_{\mathsf eF,E})$, then\/ $\mathsf A$ lies in the image of\/ $\imath_{\mathsf
eF,E}$.
\item For a twist chart on a restricted chart
\textup{(}Proposition~\textup{\ref{prop:pb-nested}}%
\textup{)} the same holds with the two levels: an invariant set contained in the image of\/
$\mathsf R_1^\circ$ lies in the image of the first frozen graph, and if the coordinates of its
points on the first graph lie in\/ $\Theta(\mathsf R_2^\circ)$, where\/ $\Theta$ is injective
on a neighbourhood of\/ $\mathsf R_2^\circ$, it lies in the image of the second frozen graph.
\end{enumerate}
\end{lemma}

\begin{proof}
(a) is Proposition~\ref{prop:pb-twist}(d) and its proof, together with \ref{T3r} for the
frozen twist chart. (b) The map\/ $\Xi=\Xi_{\mathsf eF,E}=\ell_{F,E}\circ\Psi$ is an injective
local diffeomorphism of\/ $\widetilde{\mathcal V}_0'$, hence a diffeomorphism of this set onto
an open subset
of\/ $\Reg_{F,E}$; we write $\Xi^{-1}$ for its inverse. Let $p\in\mathsf A$. Then $\phi^{\mathsf t}(p)\in\mathsf A\subset
\Xi(\mathsf R^\circ)$ for all $\mathsf t$, and $z(\mathsf t)=\Xi^{-1}(\phi^{\mathsf t}(p))$ is
a curve of class $C^1$ with $\dot z=\Xi^*X$. The fields $\Xi^*X$ and
$\mathcal X=\partial_s+X_{\mathcal K}$ both span the kernel of $d(\vartheta-\mathcal K\,ds)$
(proof of Lemma~\ref{lem:ring-reduced}), and the component of $\mathcal X$ along $\partial_s$
is one; hence $\Xi^*X=ds(\Xi^*X)\,\mathcal X$, and $ds(\Xi^*X)=\kappa^{-1}
\partial_P\mathbf H_{\mathsf eF}\ge\nu_0/(2\kappa)$ by \eqref{eq:pb-level-form} and
Lemma~\ref{lem:pb-level}(a). Thus the lifted time $s$ is a strictly increasing function of\/
$\mathsf t$ with $s\to\pm\infty$ as $\mathsf t\to\pm\infty$, and $z$, parametrized by $s$, is a
solution of the system of the chart, defined for all $s$, with values in\/ $\mathsf R^\circ$.
(c) follows in the same way from Proposition~\ref{prop:pb-nested}(d).
\end{proof}

The compactness of the invariant set is not needed. In Section~\ref{sec:covering} the
statement is applied to the suspension of an invariant subring of a nearby record, which
lies in the image of\/ $\mathsf R^\circ$ because it lies near the suspension of a ring of the
centre with a margin to the boundary.

Let $\mu$ be the exponent of \ref{N1} for the operator $L_0$ of the datum, as in Step~2 of the
proof of Theorem~\ref{thm:hyp}, and $\mu_f=\mu/2$ the number of \ref{T4r} in
Proposition~\ref{prop:ring-normal}. The fibres of the cut-off system are denoted by\/
$\mathsf W^{s,u}_{\rm cut}(s,w;\xi)$, $\xi\in\mathsf E_\mp$, with the base
$(w,\mathsf Z_{\hat F,E}(s,w))$; the fibres of the frozen twist chart are their restrictions
to the bases over\/ $\mathsf P$ and to\/ $|\xi|<r_f$, written in the coordinates $(a,p)$ of the
base (proof of Proposition~\ref{prop:pb-twist}(b)).

\begin{lemma}[capture of asymptotic orbits]\label{lem:pb-fibre}
Let $(\hat F,E)\in\hat U\times J$, and let $|\cdot|$ be the Euclidean norm of the coordinates
of the datum.
\begin{enumerate}[label=\textup{(\alph*)},leftmargin=*]
\item Let $\tilde z(s)$, $s\le s_0$, be a solution of the system of\/ $\mathcal K_{\hat F,E}$
with values in\/ $\mathsf R^\circ$, and let $b(s)=(w_b(s),\mathsf Z_{\hat F,E}(s,w_b(s)))$,
$s\le s_0$, be a solution of this system on the frozen graph with values in\/ $\mathsf
R^\circ$.
Suppose that
\[
 |\tilde z(s)-b(s)|\le C\,e^{\beta(s-s_0)}\qquad(s\le s_0)
\]
for some $C$ and some $\beta\ge\mu_f/2$. Then $\tilde z(s)=\mathsf W^u_{\rm cut}(s,w_b(s);
\xi(s))$ for all $s\le s_0$, with\/ $|\xi(s)|\le C_1|\tilde z(s)-b(s)|$, where $C_1$ depends
only
on the norms of Step~\textup{2}. If\/ $b(s)=\imath_{\hat F,E}(s,x(s))$ with $x(s)\in\T\times
\mathsf P$, then $\tilde z(s)=\mathsf W^u_{\hat F,E}(s,x(s),\xi(s))$ with\/ $|\xi(s)|<r_f$ for
$s\le s_0-T$, where $C_1Ce^{-\beta T}<r_f$.
\item \emph{Uniqueness of the base.} If\/ $\tilde z$ is as in \textup{(a)} and $b'(s)$,
$s\le s_0$, is a solution of the cut-off system on the frozen graph such that
$e^{\mu_f|s|/4}|\tilde z(s)-b'(s)|\to0$ as $s\to-\infty$, then $b'=b$. In particular $b$ is
the only solution on the frozen graph to which\/ $\tilde z$ converges with an exponential rate
greater than $\mu_f/4$, and\/ $\tilde z$ converges to $b$ with the rate $\mu_f$.
\item The same holds for $s\ge s_0$, with the stable fibres and $s\to+\infty$.
\item \emph{Physical form.} Suppose that\/ $\Psi$ is injective on an open subset\/
$\widetilde{\mathcal V}_0'$ of\/ $\widetilde{\mathcal V}_0$ which contains the closure of\/
$\mathsf R^\circ$,
let $F$ be in the sector, $\mathsf eF\in\hat U$, $E\in J$, and let $p,p'\in\Lambda_{F,E}$ be
two
points whose backward orbits lie in\/ $\Xi_{\mathsf eF,E}(\mathsf R^\circ)$, the orbit of $p'$
in the image of the frozen graph, and such that the angle of the clock has the same value
at $p$ and at $p'$. Parametrize the two orbits by the lifted angle $t$ of the
clock, $p(t)$, $p'(t)$, $t\le t_0$, with $p(t_0)=p$, $p'(t_0)=p'$. If\/
$\dist(p(t),p'(t))\le Ce^{\beta'(t-t_0)}$ for $t\le t_0$, with a Riemannian distance on the
phase space and with $\beta'\ge\mu_f/(2\kappa)$, then $\Xi_{\mathsf eF,E}^{-1}(p)$ lies on the
strong unstable fibre of the cut-off system with the base $\Xi_{\mathsf eF,E}^{-1}(p')$, and
this base is unique in the sense of \textup{(b)}; here $\Xi_{\mathsf eF,E}^{-1}$ is the inverse
of the restriction of\/ $\Xi_{\mathsf eF,E}$ to\/ $\widetilde{\mathcal V}_0'$.
\item For a twist chart on a restricted chart, \textup{(a)}--\textup{(c)} hold for the system
of the restricted chart and the second datum. If, moreover, the second frame\/ $\Theta$ is
injective on a neighbourhood of the closure of\/ $\mathsf R_2^\circ$, then \textup{(d)} holds
with $\Xi_{\mathsf eF,E}$ replaced by the map
$\Xi^{(2)}_{\mathsf eF,E}=\Xi_{1,\mathsf eF,E}\circ\imath_{1,\mathsf eF,E}\circ\Theta$, with
$\mathsf R^\circ$ replaced by $\mathsf R_2^\circ$, with the orbits of $p$ and $p'$ in the image
of the first frozen graph, and with the clock relation $t=\kappa s'+\kappa_1\kappa_2'+\kappa_0$,
$\kappa=\kappa_1\kappa_2$, where $\kappa_1$, $\kappa_0$ are the constants of the first frame
and $s'$ is the time of the restricted chart.
\end{enumerate}
\end{lemma}

\begin{proof}
(a) By Lemma~\ref{lem:pb-elim}(d), $\tilde z$ and $b$ are solutions of the cut-off system on
$(-\infty,s_0]$; $b$ extends to a solution of the cut-off system on the graph for all $s$.
The norm of\/ $\mathsf E$ in Step~2 is equivalent to the Euclidean norm. The hypothesis of
Theorem~\ref{thm:fibres}(c), in the version for $t\le t_0$, holds at every initial time
$s\le s_0$ with $\mu'=\beta\ge\mu_f/2=\mu/4$. Hence $\tilde z(s)$ lies on the fibre
$\mathsf W^u_{\rm cut}(s,w_b(s);\xi(s))$, where $\xi(s)$ is the component in\/ $\mathsf E_+$
of $\tilde z(s)-b(s)$ (Theorem~\ref{thm:fibres}(a)); this component is bounded by the norm of
the difference, up to the constant of the equivalence of the norms. The last assertion
follows from the definition of the fibres of the frozen twist chart.

(b) By Theorem~\ref{thm:fibres}(a), $|\tilde z(s)-b(s)|\le2M|\xi(s_0)|e^{-\mu_1(s_0-s)}$ with
$\mu_1=\mu/2=\mu_f$. The solution $\tilde z$ satisfies the hypothesis of the first part of
Theorem~\ref{thm:fibres}(c), in the version for $t\le t_0$, with respect to $b$, and by
hypothesis $|\tilde z(s)-b'(s)|$ tends to zero faster than $e^{-\mu|s|/8}=e^{-\mu_f|s|/4}$; by
the second part of Theorem~\ref{thm:fibres}(c), $b'=b$.

(c) is proved in the same way. (d) The map\/ $\Xi=\Xi_{\mathsf eF,E}$ is a diffeomorphism of\/
$\widetilde{\mathcal V}_0'$ onto an open set, and\/ $\overline{\mathsf R^\circ}$ is compact
\textup{(}modulo\/ $\Gamma$\textup{)} and contained in\/ $\widetilde{\mathcal V}_0'$; so\/
$\Xi^{-1}$ is Lipschitz on\/ $\Xi(\overline{\mathsf R^\circ})$, in the coordinates of the datum
on a lift. As in the proof of Lemma~\ref{lem:pb-ring}(b), the
preimages of the backward orbits are solutions $\tilde z$, $b$ of the system of the chart with
values in\/ $\mathsf R^\circ$, parametrized by the lifted time, and along each of them the
lifted angle of the clock is $t=\kappa s+\kappa_0+k$ with an integer $k$ which is constant
along the solution. Hence the times of the preimages of $p(t)$ and of $p'(t)$ differ by a
constant multiple of $1/\kappa$. This constant is a multiple of $d$: the distance between
$p(t)$ and $p'(t)$ tends to zero as $t\to-\infty$, and\/ $\Xi^{-1}$ is uniformly continuous on\/
$\Xi(\overline{\mathsf R^\circ})$, so the difference of the times tends to zero modulo $d$.
After a translation of the lifted time of $b$ by a multiple of $d$, points of the two orbits
with the same $t$ correspond to the same $s$,
so $|\tilde z(s)-b(s)|\le C'e^{\beta'\kappa(s-s_0)}$ with $\beta'\kappa\ge\mu_f/2$, and (a),
(b) apply. (e) The second level is again an elimination datum, and the proofs of
\textup{(a)}--\textup{(c)} apply to its cut-off system. For (d): the map
$\Xi_{1,\mathsf eF,E}\circ\imath_{1,\mathsf eF,E}$ is an injective immersion
\textup{(}Proposition~\ref{prop:pb-nested}(a)\textup{)}, so $\Xi^{(2)}_{\mathsf eF,E}$ is an
injective immersion on a compact neighbourhood of\/ $\overline{\mathsf R_2^\circ}$, hence a
homeomorphism of it onto its image, and its inverse is Lipschitz on the image of\/
$\overline{\mathsf R_2^\circ}$ for the ambient distance: otherwise there would be points
$v_j\ne v_j'$ with $|\Xi^{(2)}(v_j)-\Xi^{(2)}(v_j')|/|v_j-v_j'|\to0$, whose limits would contradict
the injectivity or, if they coincide, the immersivity at the limit. The preimages of the
orbits are solutions of the system of the restricted chart, by the argument of
Lemma~\ref{lem:pb-ring}(b) applied to the invariant image of the first graph
\textup{(}Proposition~\ref{prop:pb-nested}(b),(d)\textup{)}, and the clock relation is
$t=\kappa_1(\kappa_2s'+\kappa_2')+\kappa_0$. The proof of (d) applies.
\end{proof}

Thus the rate $\mu_f/2$ is needed to place a point on a fibre, and the rate $\mu_f/4$ to
identify the base; the rate $\frac12\mu_f$ in the converse part of \ref{T4r} is the first one.
In the records of Section~\ref{sec:covering} the exponent of the convergence is fixed strictly
between $\mu_f/2$ and the rate $\mu_f$ which the fibres provide, so that it persists under
small changes of the data.
}{}
\IfFileExists{sections/51-periodic.tex}{\section{Periodic violations}\label{sec:periodic}

In this section we construct route charts for the failures of the periodic exclusions
\ref{Pe1}--\ref{Pe3} of Definition~\ref{def:dyn-periodic} in the regular domain of a route.
The equations are written in \emph{clock sections} of the level, by means of the maps of the
flow from one section to another within a window of time. The unknowns are points of a
section, and for \ref{Pe3} also lines in the tangent spaces of local invariant manifolds of
two hyperbolic cycles. The probes of Lemma~\ref{lem:pb-box} are placed on a short arc of an
orbit which is passed only once. In the last subsection we show that a level without the
configurations considered here satisfies \ref{Pe1}--\ref{Pe3}.

\subsection{Setting}\label{ss:pv-setting}
Throughout the section $F_0\in\Sect(O,\bar a)$, $E_0\in\cI$ and $\varrho\in\{1,2\}$ are
fixed, and $Y$, $\mathsf e$, $k$-regular maps and route charts are those of
Definitions~\ref{def:rc-regular} and~\ref{def:rc-chart}. We put $\hat F_0=\mathsf eF_0$. For
$\hat F\in Y$ the function $H+\hat F$ is defined on $\T^n\times D$;
$X_{\hat F}=(\partial_p(H+\hat F),-\partial_\theta\hat F)$ denotes its Hamiltonian vector
field and $\phi^t_{\hat F}$ its local flow. Let
\[
 \Lambda_{\hat F,E}=\{(\theta,p)\in\T^n\times D:\ H(p)+\hat F(\theta,p)=E\},\qquad
 \Reg_{\hat F,E}=\Lambda_{\hat F,E}\cap\bigl(\T^n\times\mathcal U^\varrho\bigr).
\]
Since $\mathsf eF=F$ on a neighbourhood of\/ $\T^n\times\overline{\mathcal U^\varrho}$, we have
$\Reg_{\mathsf eF,E}=\Reg^\varrho_{F,E}$ and the flows of $H+\mathsf eF$ and $H+F$ coincide on
$\T^n\times\mathcal U^\varrho$. Cycles, multipliers, actions, the sets $W^s_\Reg$, $W^u_\Reg$
and links are defined for $(\hat F,E)$ as in Section~\ref{ss:dyn-chains}. All statements are
local near a \emph{centre}, a point whose components in $Y$ and $\R$ are $\hat F_0$ and $E_0$;
a neighbourhood of
$(\hat F_0,E_0)$ is always a product $\hat U\times J$ of an open set $\hat U\subset Y$ and an
open interval $J$, and all constants may depend on the centre.

Let $\lambda=p\cdot d\theta$ and $\Omega=d\lambda=dp\wedge d\theta$. For every function $K$ of
class $C^1$ the Hamiltonian field $X_K=(\partial_pK,-\partial_\theta K)$ satisfies
\begin{equation}\label{eq:pv-iX}
 \Omega(V,X_K)=dK(V)\qquad\text{for all tangent vectors }V .
\end{equation}
In particular $\Omega(V,X_{\hat F})=0$ if $V$ is tangent to a level of $H+\hat F$, and the flow
$\phi^t_{\hat F}$ preserves $\Omega$ \cite[Chapter~22]{Lee13}.

\emph{Linear algebra.} On $\R^{2n-2}$ with coordinates $y=(x,z)\in\R^{n-1}\times\R^{n-1}$ we
use the matrix $J=\left(\begin{smallmatrix}0&-I\\I&0\end{smallmatrix}\right)$; then
$dz\wedge dx(v,w)=v^tJw$, $J^t=-J=J^{-1}$. A real matrix $M$ is \emph{symplectic} if
$M^tJM=J$, and
\[
 \mathfrak{sp}=\mathfrak{sp}(2n-2)=\{L:\ L^tJ+JL=0\}=\{JS:\ S=S^t\} ;
\]
indeed $L\in\mathfrak{sp}$ if and only if $JL$ is symmetric, and then $L=J(-JL)$. If $M$ is
symplectic, then $M^tJ=JM^{-1}$, and $L\mapsto M^{-1}LM$ maps $\mathfrak{sp}$ onto itself. For
a function $\mathsf q$ on an open subset of\/ $\R^{2n-2}$ its Hamiltonian field with respect to
$dz\wedge dx$ is $X_{\mathsf q}=c\,J\nabla\mathsf q$, where $c=-1$ with the sign convention of
Lemma~\ref{lem:pb-box}; nothing below depends on the value of $c\in\{1,-1\}$.

\emph{Calculus.} A map is \emph{regular} if it is $1$-regular. We use the facts of
Lemmas~\ref{lem:rc-regular} and~\ref{lem:rc-calculus}: a $k$-regular map
is continuous, its first variations exist and are jointly continuous, and its derivatives in
the finite-dimensional variables are continuous; along a $C^\infty$ curve
$u\mapsto\hat F_u$ the derivative of $\Phi(\hat F_u,x)$ at $u=0$ is
$\dvar\Phi(\hat F_0,x)[\partial_u\hat F_u|_{u=0}]$; sums, products and compositions of
$k$-regular maps are $k$-regular; the implicit function theorem holds in the class of
$k$-regular maps (with neighbourhoods of the form $\hat U\times W$ and uniqueness of the
solution there); the local flow of a $k$-regular vector field is defined on an open set and is
$k$-regular; and the evaluation $(\hat F,w)\mapsto\hat F(w)$ together with its derivatives in
$w$ of orders $\le b-k$ is $k$-regular. We say that $\Phi(\hat F,x)$ is \emph{$k$-regular with
$j$ space derivatives} if $\Phi$ and its derivatives in $x$ of orders $\le j$ are $k$-regular.
For a fixed smooth family $\gamma:G\to\hat U$ \textup{(}Section~\ref{ss:rc-regular}\textup{)}
the derivatives of order $\le j$ in $x$ of a composite are
polynomials in the derivatives of order $\le j$ of the factors, and the derivatives of an
implicit function are obtained by implicit differentiation; hence this class is closed under
sums, products, compositions and the implicit function theorem. The derivatives of order
$\le j$ of a flow with respect to the initial point satisfy the variational equations of
orders $\le j$, a system whose right-hand side is polynomial in the unknowns with
coefficients $D^iX$, $i\le j$; applying the statement on flows to this system we see that the
flow of a vector field which is $k$-regular with $j$ space derivatives is $k$-regular with $j$
space derivatives. Since $X_{\hat F}$ involves the first derivatives of $\hat F$, it is
$k$-regular with $j$ space derivatives whenever $j+k\le b-1$; hence so is $\phi^t_{\hat F}(w)$,
as a function of $(\hat F,t,w)$ on its open domain of definition. Below only $j,k\le2$ occur;
since $b=20$ \textup{(}Section~\ref{sec:route-charts}\textup{)}, the condition $j+k\le b-1$ is always satisfied.

\emph{A standing assumption.} Let $c_\varrho=\min\{|\nabla H(p)|:p\in\overline{\mathcal
U^\varrho}\}>0$ (Section~\ref{ss:dyn-level}). We assume
\begin{enumerate}[label=\textup{(A)},leftmargin=*]
\item\label{pv-A} $|\partial_{p_i}F(\theta,p)|\le c_\varrho/(4\sqrt n)$ for all
$F\in\Sect(O,\bar a)$, all indices $i\le n$ and all
$(\theta,p)\in\T^n\times\overline{\mathcal U^\varrho}$; moreover, for the clock charts of
Lemma~\ref{lem:pv-chart} below at the points of\/ $\overline{\mathcal U^\varrho}$, with the
numbers $\rho_0$, $\nu_0$ of Section~\ref{ss:level-function}, which do not depend on the
point, the perturbations of the sector satisfy the hypothesis of Lemma~\ref{lem:level-F} with
$r=0$ and with a number $c_0\le\min(1,\nu_0)\,\rho_0/2$.
\end{enumerate}
This is condition \ref{O14} of Section~\ref{ss:vi-order}; the bound for $c_0$ is allowed,
because Lemma~\ref{lem:level-F} holds with every smaller number $c_0$, and it is one more
upper bound for $\bar a$ of the same kind.

\emph{The probes.} Lemma~\ref{lem:pb-box} is used in the following form, for the clock charts
of Lemma~\ref{lem:pv-chart} below and their reduced systems.
\begin{enumerate}[label=\textup{(PB)},leftmargin=*]
\item\label{pv-PB} Let $\tilde M$ be a clock chart with coordinates $(\tilde x,\tilde
t,\tilde z,\tilde P)$ as in Lemma~\textup{\ref{lem:pv-chart}}, let $t_0<t_1<t_0+1$, and let
$\tilde y_0\in\R^{2n-2}$ be such that the solution of the reduced system of $(\hat F_0,E_0)$
with the value $\tilde y_0$ at $\tilde t=t_0$ is defined on $[t_0,t_1]$ and stays in the domain
of Lemma~\textup{\ref{lem:pv-chart}(b)}. Let $\mathcal N\subset\T^n\times\mathcal U^\varrho$ be
an open neighbourhood of the corresponding orbit arc $C$ of $\phi^t_{\hat F_0}$, and
$\mathcal N_\circ=\{w\in\mathcal N:\ \tilde t(w)\in(t_0,t_1)\bmod 1\}$. For every polynomial
$\mathsf q$ on $\R^{2n-2}$ there is a $C^\infty$ curve $u\mapsto\hat F_u$,
$|u|<u_{\mathsf q}$, in $Y$ with $\hat F_0=\mathsf eF_0$, whose tangent
$\hat P_{\mathsf q}=\partial_u\hat F_u|_{u=0}$ depends linearly on $\mathsf q$, such that
$\hat F_u-\hat F_0$ vanishes outside a compact subset of\/ $\mathcal N_\circ$ for every $u$,
and the transition maps $T^{\mathrm{tr}}_u$ of the reduced systems of $(\hat F_u,E_0)$ from
$\tilde t=t_0$ to $\tilde t=t_1$ satisfy
$\partial_uT^{\mathrm{tr}}_u|_{u=0}=X_{\mathsf q}\circ T^{\mathrm{tr}}_0$ on a neighbourhood
of\/ $\tilde y_0$.
\end{enumerate}
By Lemma~\ref{lem:pv-chart}(e) below, the points $(\tilde x,\tilde t,\tilde z,E_0)$ of the
arc lie in $\T^{n-1}\times\T\times\Int\Ball_*\times\Int\cI_*$ for the data of
Section~\ref{ss:level-function} of the integer clock chart $\tilde M$, $F_0$ satisfies the
hypothesis of Lemma~\ref{lem:level-F} with $r=0$ for this chart, and near the arc the reduced
systems of Lemma~\ref{lem:pv-chart}(d) are those of the level functions of
Lemmas~\ref{lem:level-F} and~\ref{lem:pb-level}, for $\hat F$ close to $\hat F_0$; so
\ref{pv-PB} is Lemma~\ref{lem:pb-box} in the form stated after its proof. The support condition is the statement of
Lemma~\ref{lem:pb-box} that the reduced Hamiltonian is changed only in the box between the two
clock times and only near the arc: $\hat F_u-\hat F_0$ vanishes outside the union of the
segments of Lemma~\ref{lem:pb-realize} over the support of the function $\mathsf b$ of
Lemma~\ref{lem:pb-box}, whose length in the momentum of the clock is $4\eta'$, where the length
$\eta'$ of the probe is a free small parameter \textup{(}Lemma~\ref{lem:pb-realize}\textup{)};
so this union is a compact subset of\/ $\mathcal N_\circ$ if the box and $\eta'$ are small.

\subsection{Clock sections}\label{ss:pv-sections}

\begin{lemma}[clock charts at a point]\label{lem:pv-chart}
Let $w^0=(\theta^0,p^0)\in\Reg_{\hat F_0,E_0}$, let $i$ be an index with
$|\partial_{p_i}H(p^0)|=\max_l|\partial_{p_l}H(p^0)|$, $\sigma=\sign\partial_{p_i}H(p^0)$, and
let $M$ be the matrix whose rows are the unit vectors $e_l$, $l\ne i$, in increasing order,
followed by $\sigma e_i$. Then $M\in GL(n,\Z)$ is a clock chart near $p^0$
\textup{(}Definition~\textup{\ref{def:clock})}; its coordinates are
$x=(\theta_l)_{l\ne i}$, $t=\sigma\theta_i$, $z=(p_l)_{l\ne i}$, $P=\sigma p_i$, and
$p\cdot d\theta=z\cdot dx+P\,dt$. Let $(x^0,t^0,z^0,P^0)$ be the coordinates of $w^0$. There
are open neighbourhoods $\hat U_0$ of\/ $\hat F_0$, $\mathcal N_0$ of $(x^0,t^0,z^0)$ in
$\T^{n-1}\times\T\times\R^{n-1}$ and $J_0$ of $E_0$, a number $\rho_1>0$ and a function
$h_{\hat F}(x,t,z,E)$ on $\hat U_0\times\mathcal N_0\times J_0$ with the following properties,
where $\mathcal C_0$ is the set of the points with $(x,t,z)\in\mathcal N_0$,
$|P-P^0|<\rho_1$.
\begin{enumerate}[label=\textup{(\alph*)},leftmargin=*]
\item $\mathcal C_0\subset\T^n\times D$, and $\partial_P(H+\hat F)>0$ on $\mathcal C_0$ for
$\hat F\in\hat U_0$.
\item For $(\hat F,E)\in\hat U_0\times J_0$ a point of\/ $\mathcal C_0$ lies on
$\Lambda_{\hat F,E}$ if and only if $P=-h_{\hat F}(x,t,z,E)$; moreover
$|h_{\hat F}+P^0|<\rho_1/2$.
\item $h$ is $k$-regular with $j$ space derivatives \textup{(}in $(x,t,z,E)$\textup{)} for
$j+k\le b$.
\item On $\Lambda_{\hat F,E}\cap\mathcal C_0$ the clock $t$ increases along the solutions:
$dt/d\mathsf t=\partial_P(H+\hat F)$ in the time $\mathsf t$ of the flow. Parametrized by
$t$ the solutions satisfy the reduced system \eqref{eq:reduced-system} with $h_F$ replaced
by $h_{\hat F}$; the restriction of $p\cdot d\theta$ to this set is $z\cdot dx-h_{\hat F}\,dt$.
\item Let $\Ball_*$, $\cI_*$, $\rho_0$, $\nu_0$ be the data of
Section~\ref{ss:level-function} for the integer clock chart $M$ with the base point
$p_*=p^0$, and let $F_0$ satisfy the hypothesis of Lemma~\ref{lem:level-F} with $r=0$ and
with $c_0\le\min(1,\nu_0)\,\rho_0/2$ \textup{(}condition~\ref{pv-A}\textup{)}. After
shrinking, $\mathcal N_0\times J_0\subset\T^{n-1}\times\T\times\Int\Ball_*\times\Int\cI_*$,
$h_{\hat F_0}$ is the function $h_{F_0}$ of Lemma~\ref{lem:level-F} on
$\mathcal N_0\times J_0$, and the following holds: if\/ $\hat F\in\hat U_0$,
$(x,t,z,E)\in\mathcal N_0\times J_0$ and $(H+\hat F)(x,t,z,-h')=E$ with
$|h'-h_{F_0}(x,t,z,E)|<\rho_1/2$, then $h'=h_{\hat F}(x,t,z,E)$. In particular, the level
function of Lemma~\ref{lem:pb-level}, constructed for a compact set\/ $\mathsf K$, coincides
with $h_{\hat F}$ on every compact subset of\/ $W_{\mathsf K}\cap(\mathcal N_0\times J_0)$ for
$\hat F$ close to $\hat F_0$.
\end{enumerate}
\end{lemma}

\begin{proof}
The matrix $M$ is a signed permutation matrix, so $M\in GL(n,\Z)$, and the formulas for the
coordinates follow from $(x,t)=M\theta$, $p=\sum_{l\ne i}z_le_l+P\sigma e_i$. We have
$k_n\cdot\nabla H(p^0)=|\partial_{p_i}H(p^0)|\ge|\nabla H(p^0)|/\sqrt n\ge c_\varrho/\sqrt n$,
since $p^0\in\mathcal U^\varrho$; so $M$ is a clock chart near $p^0$. By \ref{pv-A},
$\partial_P(H+\hat F_0)(w^0)=\sigma\partial_{p_i}H(p^0)+\sigma\partial_{p_i}F_0(w^0)\ge
3c_\varrho/(4\sqrt n)$, because $\hat F_0=F_0$ near $w^0$. By continuity of
$(\hat F,w)\mapsto\partial_P(H+\hat F)(w)$ there are $\hat U_0$, $\mathcal N_0$, $\rho_1$ such
that (a) holds, $\mathcal C_0$ lies in the neighbourhood of\/
$\T^n\times\overline{\mathcal U^\varrho}$ on which $\mathsf eF_0=F_0$, and
$\partial_P(H+\hat F)\ge c_\varrho/(2\sqrt n)$ on $\mathcal C_0$. Hence
$P\mapsto(H+\hat F)(x,t,z,P)$ is strictly
increasing on $(P^0-\rho_1,P^0+\rho_1)$, which gives uniqueness in (b). At the centre the
values of $H+\hat F_0$ at the points $(x^0,t^0,z^0,P^0\pm\rho_1/2)$ are $>E_0$ and $<E_0$
respectively; after
shrinking $\hat U_0$, $\mathcal N_0$ and choosing $J_0$ this holds with $(\hat F,x,t,z,E)$ in
place of $(\hat F_0,x^0,t^0,z^0,E_0)$, which gives existence (intermediate value theorem) and
the bound in (b). By the implicit function theorem for regular maps
the solution is $k$-regular near every point; by uniqueness these local solutions form one map
$h$. The derivatives of $h$ of order $\le j$ are obtained by implicit differentiation and
involve the derivatives of $\hat F$ of orders $\le j$, which gives (c). The proof of
Lemma~\ref{lem:reduction} uses only $\partial_P(H+\hat F)>0$ and the identity
$(H+\hat F)(x,t,z,-h_{\hat F})=E$; it gives (d).

(e) The point $z^0$ is the centre of\/ $\Ball_*$, and
$|E_0-H(p^0)|=|F_0(w^0)|\le c_0\le\rho_0/2$; so the first inclusion holds after shrinking. Let
$h(z,E)$, without an index, be the level function of $H$
\textup{(}Section~\ref{ss:level-function}\textup{)}, as in \eqref{eq:pb-monotone}.
Then $P^0=-h(z^0,H(p^0))$, and since the speed of the clock is at least $2\nu_0$ on
$\mathcal N_*$, $|P^0+h(z^0,E_0)|\le c_0/(2\nu_0)\le\rho_0/4$; moreover
$|h_{F_0}-h|\le\rho_0/2$. So $P^0$ and $-h_{F_0}(x^0,t^0,z^0,E_0)$ are zeros of the function
$P\mapsto(H+F_0)(x^0,t^0,z^0,P)-E_0$ in the interval $|P+h(z^0,E_0)|\le\rho_0$, on which it is
strictly increasing by \eqref{eq:pb-monotone}; hence they are equal. By the continuity of
$h_{F_0}$, after shrinking, $|h_{F_0}+P^0|<\rho_1/2$ on $\mathcal N_0\times J_0$. If $h'$ is
as in the statement, then $|h'+P^0|<\rho_1$, so the point $(x,t,z,-h')$ lies in $\mathcal
C_0$, and $h'=h_{\hat F}(x,t,z,E)$ by the uniqueness in (b); for $\hat F=\hat F_0$, which is
$F_0$ on $\mathcal C_0$, and $h'=h_{F_0}$ this gives $h_{\hat F_0}=h_{F_0}$. The level function
of
Lemma~\ref{lem:pb-level} solves the same equation, and on a compact set it is uniformly close
to $h_{F_0}$ for $\hat F$ close to $\hat F_0$ by Lemma~\ref{lem:pb-level}(d); this gives the
last assertion.
\end{proof}

We call $(x,t,z)$ with $P=-h_{\hat F}$ the coordinates of the chart on the level, and the
system in (d) the reduced system of $(\hat F,E)$ in the chart.

\begin{definition}[clock sections]\label{def:pv-section}
A \emph{clock section} is a triple $\Sigma=(M,t_0,\mathsf D)$, where $M$ is a chart of
Lemma~\ref{lem:pv-chart} at a point of\/ $\Reg_{\hat F_0,E_0}$, with its objects $\hat U_0$,
$\mathcal N_0$, $J_0$, $\rho_1$, $h$; $t_0\in\T$; and $\mathsf D\subset\R^{n-1}\times\R^{n-1}$
is an open box with compact closure $\overline{\mathsf D}$, such that $(x,z)\mapsto([x],t_0,z)$
maps $\overline{\mathsf D}$ injectively into $\mathcal N_0$ \textup{(}$[x]$ is the class of
$x$ modulo $\Z^{n-1}$\textup{)}. For $(\hat F,E)\in\hat U_0\times J_0$ and $y=(x,z)\in
\overline{\mathsf D}$ let $\iota_{\hat F,E}(y)$ be the point with the coordinates
$([x],t_0,z,-h_{\hat F}([x],t_0,z,E))$, and put $\Sigma_{\hat F,E}=\iota_{\hat F,E}(\mathsf D)$,
$\overline\Sigma_{\hat F,E}=\iota_{\hat F,E}(\overline{\mathsf D})$. We require
$\overline\Sigma_{\hat F,E}\subset\T^n\times\mathcal U^\varrho$ for $(\hat F,E)\in\hat
U_0\times J_0$; since $\overline{\mathsf D}$ is compact and $h$ continuous, this holds after
shrinking $\hat U_0\times J_0$ if it holds for $(\hat F_0,E_0)$. The \emph{coordinates} of a
point $\iota_{\hat F,E}(y)$ are $y$.
\end{definition}

\begin{lemma}\label{lem:pv-section}
Let $\Sigma=(M,t_0,\mathsf D)$ be a clock section and $(\hat F,E)\in\hat U_0\times J_0$.
\begin{enumerate}[label=\textup{(\alph*)},leftmargin=*]
\item $\iota_{\hat F,E}$ is an embedding of class $C^{b}$ of a neighbourhood of\/
$\overline{\mathsf D}$ into $\Reg_{\hat F,E}$, $\iota_{\hat F,E}^*\Omega=dz\wedge dx$, and
$dt(X_{\hat F})>0$ on $\overline\Sigma_{\hat F,E}$; in particular $\Sigma_{\hat F,E}$ is a
local section of the flow in $\Lambda_{\hat F,E}$, and $T_w\Lambda_{\hat F,E}=\R X_{\hat
F}(w)\oplus D\iota_{\hat F,E}(\R^{2n-2})$ at $w=\iota_{\hat F,E}(y)$. Moreover
$\overline\Sigma_{\hat F,E}$ is the set of the points of\/ $\Lambda_{\hat F,E}$ with
coordinates $([x],t_0,z,P)$, $(x,z)\in\overline{\mathsf D}$, $|P-P^0|<\rho_1$.
\item If $(\hat F_l,E_l)\to(\hat F,E)$ in $\hat U_0\times J_0$, $w_l\in\overline\Sigma_{\hat
F_l,E_l}$ and $w_l\to w$, then $w\in\overline\Sigma_{\hat F,E}$.
\item Every point $w^0$ of\/ $\Reg_{\hat F_0,E_0}$ lies on $\Sigma_{\hat F_0,E_0}$ for some
clock section $\Sigma$. If $w^0$ lies on a cycle $\gamma$ of\/ $\Reg_{\hat F_0,E_0}$, then
$\Sigma$ can be chosen with $\gamma\cap\overline\Sigma_{\hat F_0,E_0}=\{w^0\}$.
\end{enumerate}
\end{lemma}

\begin{proof}
(a) The map $\iota_{\hat F,E}$ is the graph map of a $C^b$ function in linear coordinates,
hence an embedding. On $\{t=t_0\}$ the form $dp\wedge d\theta=dz\wedge dx+dP\wedge dt$ reduces
to $dz\wedge dx$. By Lemma~\ref{lem:pv-chart}(a),(d), $dt(X_{\hat F})=\partial_P(H+\hat F)>0$, so
$X_{\hat F}$ is not tangent to $\{t=t_0\}$, which contains $\Sigma_{\hat F,E}$; the splitting of
$T_w\Lambda_{\hat F,E}$ follows by counting dimensions. The last assertion is
Lemma~\ref{lem:pv-chart}(b).

(b) Write $w_l=\iota_{\hat F_l,E_l}(y_l)$. A subsequence of $y_l$ converges to some
$y\in\overline{\mathsf D}$, and by continuity of $(\hat F,E,y)\mapsto\iota_{\hat F,E}(y)$ we get
$w=\iota_{\hat F,E}(y)$.

(c) Let $M$ be the chart of Lemma~\ref{lem:pv-chart} at $w^0$, $t_0=t^0$, and let $\mathsf
D_\delta$ be the open box of radius $\delta$ about a lift $y^0$ of $(x^0,z^0)$. For small
$\delta$ the requirements of Definition~\ref{def:pv-section} hold, because $\mathcal N_0$ and
$\T^n\times\mathcal U^\varrho$ are open; and $\overline\Sigma_{\delta}:=\iota_{\hat
F_0,E_0}(\overline{\mathsf D_\delta})$ shrinks to $w^0$ as $\delta\to0$. Let $\gamma$ be a
cycle through $w^0$, of minimal period $\tau$. Choose $s_1\in(0,\tau/2)$ such that
$\phi^s(w^0)\in\mathcal C_0$ for $|s|\le s_1$ and the clock $t$ changes by less than $1$ along
this arc; as $t$ is strictly increasing along it, $\phi^s(w^0)\notin\{t=t_0\}$ for
$0<|s|\le s_1$. The compact set $\gamma\setminus\{\phi^s(w^0):|s|<s_1\}$ does not contain
$w^0$, so it is disjoint from $\overline\Sigma_\delta$ for small $\delta$. Then
$\gamma\cap\overline\Sigma_\delta=\{w^0\}$.
\end{proof}

\subsection{Window maps}\label{ss:pv-windows}
For a clock section $\Sigma'=(M',t_0',\mathsf D')$ the objects of Lemma~\ref{lem:pv-chart} are
denoted by primes.

\begin{lemma}[window maps]\label{lem:pv-window}
Let $\Sigma=(M,t_0,\mathsf D)$ and $\Sigma'=(M',t'_0,\mathsf D')$ be clock sections,
$y_0\in\mathsf D$, $w_0=\iota_{\hat F_0,E_0}(y_0)$, and $0<T_1<T_2$. Assume:
\begin{enumerate}[label=\textup{(W\arabic*)},leftmargin=*]
\item\label{pv-W1} $\phi^t_{\hat F_0}(w_0)$ is defined and lies in $\Reg_{\hat F_0,E_0}$ for
$0\le t\le T_2$;
\item\label{pv-W2} there is exactly one $T_0\in[T_1,T_2]$ with $\phi^{T_0}_{\hat F_0}(w_0)\in
\overline\Sigma'_{\hat F_0,E_0}$; moreover $T_1<T_0<T_2$ and $\phi^{T_0}_{\hat F_0}(w_0)\in
\Sigma'_{\hat F_0,E_0}$.
\end{enumerate}
Then there is a neighbourhood $\hat U\times V\times J$ of\/ $(\hat F_0,y_0,E_0)$, $V\subset
\mathsf D$, such that the following holds for $(\hat F,y,E)\in\hat U\times V\times J$.
\begin{enumerate}[label=\textup{(\alph*)},leftmargin=*]
\item $\phi^t_{\hat F}(\iota_{\hat F,E}(y))$ is defined and lies in $\Reg_{\hat F,E}$ for
$0\le t\le T_2$, and there is exactly one $T=T(\hat F,y,E)\in[T_1,T_2]$ with
$\phi^T_{\hat F}(\iota_{\hat F,E}(y))\in\overline\Sigma'_{\hat F,E}$; moreover $T_1<T<T_2$ and
the point lies in $\Sigma'_{\hat F,E}$. We define the \emph{window map} $R_{\hat F,E}(y)\in
\mathsf D'$ by $\iota'_{\hat F,E}(R_{\hat F,E}(y))=\phi^T_{\hat F}(\iota_{\hat F,E}(y))$.
\item $T$ and $R$ are $k$-regular with $j$ space derivatives \textup{(}in $y$\textup{)} for
$j+k\le b-1$.
\item $R_{\hat F,E}$ is a local diffeomorphism and $R_{\hat F,E}^*(dz'\wedge dx')=dz\wedge
dx$; thus $DR_{\hat F,E}(y)$ is symplectic.
\item \textup{(}locality\textup{)} If also $(\hat F',y,E)\in\hat U\times V\times J$ and\/
$\hat F'=\hat F$ on an open set containing the arc $\{\phi^t_{\hat F}(\iota_{\hat F,E}(y)):0\le
t\le T(\hat F,y,E)\}$, then $T(\hat F',y,E)=T(\hat F,y,E)$ and $R_{\hat F',E}(y)=R_{\hat
F,E}(y)$. In particular $T$ and $R$ do not change if\/ $\hat F$ is changed outside
$\T^n\times\mathcal U^\varrho$; and for every open set\/ $\mathcal V$ containing the arc
$\{\phi^t_{\hat F_0}(w_0):0\le t\le T_0\}$, after shrinking the neighbourhood, $T$ and $R$
depend on $\hat F$ only through its restriction to $\mathcal V$.
\item If\/ $\Sigma'=\Sigma$ and $R_{\hat F,E}(y)=y$, then $\iota_{\hat F,E}(y)$ lies on a cycle
of\/ $\Reg_{\hat F,E}$. If $T(\hat F,y,E)$ is its minimal period, the eigenvalues of
$DR_{\hat F,E}(y)$, with multiplicities, are its multipliers.
\item The same statements hold for the reversed flow $t\mapsto\phi^{-t}_{\hat F}$ under the
assumptions \ref{pv-W1}, \ref{pv-W2} for the reversed flow.
\end{enumerate}
\end{lemma}

\begin{proof}
(a) The flow is defined and continuous on an open subset of\/ $Y\times\R\times(\T^n\times
D)$ which contains $\{\hat F_0\}\times[0,T_2]\times\{w_0\}$, and $\T^n\times\mathcal U^\varrho$
is open; by compactness of $[0,T_2]$ and continuity of $\iota$ the first assertion holds on a
neighbourhood of the centre (the level is invariant). Near the point
$w_0'=\phi^{T_0}_{\hat F_0}(w_0)\in\mathcal C_0'$ we lift the clock $t'$ to a real function and
put
\[
 G(\hat F,y,E,T)=t'\bigl(\phi^T_{\hat F}(\iota_{\hat F,E}(y))\bigr)-t'_0 .
\]
$G$ is $k$-regular with $j$ space derivatives for $j+k\le b-1$, $G=0$ at $(\hat F_0,y_0,E_0,
T_0)$, and $\partial_TG=dt'(X_{\hat F})>0$ there by Lemma~\ref{lem:pv-chart}(a). By the implicit
function theorem there are a neighbourhood of\/ $(\hat F_0,y_0,E_0)$, a number $\eps>0$ and a
$k$-regular function $T(\hat F,y,E)$ such that $T$ is the only zero of $G$ in
$(T_0-\eps,T_0+\eps)$. The point $\phi^T_{\hat F}(\iota_{\hat F,E}(y))$ lies in $\mathcal C'_0$,
has the clock value $t_0'$ and the coordinates $(x',z')$ close to those of $w_0'$, which lie in
$\mathsf D'$; by Lemma~\ref{lem:pv-section}(a) it lies in $\Sigma'_{\hat F,E}$. Suppose that the
uniqueness in $[T_1,T_2]$ fails on every neighbourhood. Then there are $(\hat F_l,y_l,E_l)\to
(\hat F_0,y_0,E_0)$ and $T'_l\in[T_1,T_2]$, $T_l'\ne T(\hat F_l,y_l,E_l)$, with
$\phi^{T'_l}_{\hat F_l}(\iota_{\hat F_l,E_l}(y_l))\in\overline\Sigma'_{\hat F_l,E_l}$. For a
subsequence $T'_l\to T_*\in[T_1,T_2]$, and by continuity of the flow and
Lemma~\ref{lem:pv-section}(b), $\phi^{T_*}_{\hat F_0}(w_0)\in\overline\Sigma'_{\hat F_0,E_0}$.
By \ref{pv-W2}, $T_*=T_0$. For large $l$, $T'_l\in(T_0-\eps,T_0+\eps)$ and
$G(\hat F_l,y_l,E_l,T'_l)\in\Z$ is close to $0$, hence $0$; so $T'_l=T(\hat F_l,y_l,E_l)$, a
contradiction. Shrinking the neighbourhood we also get $T_1<T<T_2$.

(b) $T$ was obtained from the implicit function theorem, and $R=(x',z')\circ\phi^T_{\hat
F}\circ\iota_{\hat F,E}$, with $x'$ lifted to $\mathsf D'$, is a composite of maps which are
$k$-regular with $j$ space derivatives (Lemma~\ref{lem:pv-chart}(c) and the remarks on
calculus in Section~\ref{ss:pv-setting}).

(c) Put $\Psi(y)=\phi^{T(y)}_{\hat F}(\iota(y))=\iota'(R(y))$, omitting $(\hat F,E)$. Then
$D\Psi(y)v=D\phi^T D\iota(y)v+(DT(y)v)\,X_{\hat F}(\Psi(y))$. All vectors involved are tangent
to $\Lambda_{\hat F,E}$, so by \eqref{eq:pv-iX} the terms containing $X_{\hat F}$ do not
contribute to $\Omega(D\Psi v,D\Psi v')$, and since $\phi^T_{\hat F}$ preserves $\Omega$,
$\Psi^*\Omega=\iota^*\Omega=dz\wedge dx$. On the other hand
$\Psi^*\Omega=R^*\iota'^*\Omega=R^*(dz'\wedge dx')$. So $DR^tJDR=J$, $DR$ is invertible, and $R$
is a local diffeomorphism.

(d) The point $w=\iota_{\hat F,E}(y)$ lies on $\Lambda_{\hat F',E}$ because $\hat F=\hat F'$
at $w$, and it lies in $\mathcal C_0$; by Lemma~\ref{lem:pv-chart}(b),
$\iota_{\hat F',E}(y)=w$. The curve $t\mapsto\phi^t_{\hat F}(w)$, $0\le t\le T(\hat F,y,E)$,
stays in an open set on which the vector fields $X_{\hat F}$ and $X_{\hat F'}$ coincide, so it
is also the solution of $X_{\hat F'}$, by uniqueness of solutions. Its end point lies in
$\overline\Sigma'_{\hat F',E}$ by Lemma~\ref{lem:pv-section}(a) (the coordinates do not depend
on $\hat F$). By the uniqueness in (a) for $\hat F'$, $T(\hat F',y,E)=T(\hat F,y,E)$ and the
images coincide. The arcs of (a) lie in $\T^n\times\mathcal U^\varrho$, which gives the second
statement. For the third one, by continuity of the flow and of $T$ and compactness of
$[0,T_2]$, the arcs $\{\phi^t_{\hat F}(\iota_{\hat F,E}(y)):0\le t\le T(\hat F,y,E)\}$ lie in
$\mathcal V$ for $(\hat F,y,E)$ near the centre.

(e) The orbit of $w=\iota(y)$ returns to $w$ at the time $T$, so it is periodic, and by (a) it
lies in $\Reg_{\hat F,E}$. Let $T$ be the minimal period and $V_1\subset V$ a neighbourhood of
$y$. Then $\iota(V_1)$ is a local section through $w$, and its return map near $w$ is the map
$\sigma\mapsto\phi^{\tau(\sigma)}(\sigma)$ with the return time $\tau(\sigma)$ close to $T$. By
the uniqueness in (a) this map equals $\iota\circ R\circ\iota^{-1}$ near $w$, and the
multipliers of Definition~\ref{def:dyn-cycle} are the eigenvalues of $DR(y)$.

(f) The proofs apply without change to the field $-X_{\hat F}$; only $\partial_TG\ne0$ was
used.
\end{proof}

\begin{lemma}[windows around a cycle]\label{lem:pv-cycle}
Let $\gamma$ be a cycle of\/ $\Reg_{\hat F_0,E_0}$ of minimal period $\tau$, $\Sigma$ a clock
section and $y_0\in\mathsf D$ such that $w_0=\iota_{\hat F_0,E_0}(y_0)\in\gamma$ and
$\gamma\cap\overline\Sigma_{\hat F_0,E_0}=\{w_0\}$. There is $\eps_0\in(0,\tau)$ such that for
all $T_1\in(0,\eps_0]$ and $T_2\in(\tau,2\tau)$ the following holds.
\begin{enumerate}[label=\textup{(\alph*)},leftmargin=*]
\item The assumptions of Lemma~\textup{\ref{lem:pv-window}} hold with $\Sigma'=\Sigma$ and
$T_0=\tau$, for the flow and for the reversed flow.
\item There is a neighbourhood $\hat U\times V\times J$ of the centre on which the conclusions
of Lemma~\textup{\ref{lem:pv-window}} hold for both flows and $\phi^{\pm t}_{\hat
F}(\iota_{\hat F,E}(y))\notin\overline\Sigma_{\hat F,E}$ for $0<t\le T_1$.
\item If\/ $(\hat F,y,E)\in\hat U\times V\times J$ and $R_{\hat F,E}(y)=y$, then the orbit of\/
$\iota_{\hat F,E}(y)$ is a cycle of\/ $\Reg_{\hat F,E}$ of minimal period $T(\hat F,y,E)$, and
the eigenvalues of $DR_{\hat F,E}(y)$ are its multipliers. In particular the eigenvalues of
$DR_{\hat F_0,E_0}(y_0)$ are the multipliers of $\gamma$.
\end{enumerate}
\end{lemma}

\begin{proof}
(a) Since $\gamma\cap\overline\Sigma=\{w_0\}$, $\phi^t(w_0)\in\overline\Sigma$ if and only if
$t\in\tau\Z$, and $[T_1,T_2]\cap\tau\Z=\{\tau\}$; the arcs lie on $\gamma\subset\Reg$.

(b) The compact set $\overline\Sigma_{\hat F_0,E_0}$ lies in the open set $\mathcal C_0$ of
Lemma~\ref{lem:pv-chart}, on which $0<dt(X_{\hat F})$ for $\hat F\in\hat U_0$. Choose $\eps_0$
such that for $w\in\overline\Sigma_{\hat F_0,E_0}$ and $|t|\le\eps_0$ the point $\phi^t_{\hat
F_0}(w)$ lies in $\mathcal C_0$ and its clock differs from $t_0$ by less than $1/2$ (in the
lift along the arc). By continuity and compactness the same holds, with $1$ in place of $1/2$,
for $(\hat F,y,E)$ near the centre and $w=\iota_{\hat F,E}(y)$. Along such an arc the clock is
strictly monotone, so it differs from $t_0$ modulo $1$ for $0<|t|\le\eps_0$, and the point is
not in $\overline\Sigma_{\hat F,E}$. Intersect this neighbourhood with those of
Lemma~\ref{lem:pv-window} for both flows.

(c) The orbit is a cycle in $\Reg_{\hat F,E}$ by Lemma~\ref{lem:pv-window}(e). Let $\tau'$ be
its minimal period; then $T=T(\hat F,y,E)=k\tau'$ with an integer $k\ge1$. If $k\ge2$, then
$0<\tau'=T/k<T$ and $\phi^{\tau'}(\iota(y))=\iota(y)\in\Sigma_{\hat F,E}$; this
contradicts (b) if $\tau'\le T_1$ and the uniqueness of $T$ in $[T_1,T_2]$ otherwise. So $k=1$,
and Lemma~\ref{lem:pv-window}(e) applies. At the centre, $T(\hat F_0,y_0,E_0)=\tau$.
\end{proof}

The next lemma computes the effect of a probe on a window map. For a window map $R$ as in
Lemma~\ref{lem:pv-window} and a set $V_1\subset V$ we call
$\{\phi^t_{\hat F_0}(\iota_{\hat F_0,E_0}(y)):y\in V_1,\ 0\le t\le T(\hat F_0,y,E_0)\}$ the
\emph{tube} of $R$ over $V_1$.

\begin{lemma}[probes on an arc]\label{lem:pv-box}
Let $\Sigma$, $\Sigma'$, $y_0$, $T_1<T_0<T_2$ satisfy the assumptions of
Lemma~\textup{\ref{lem:pv-window}}, let $R$ be the window map, and assume that $s\mapsto
\phi^s_{\hat F_0}(w_0)$ is injective on $[0,T_0)$. Let $0<s_b<T_0$, $w_b=\phi^{s_b}_{\hat
F_0}(w_0)$, and let $\mathcal K\subset\T^n\times D$ be a compact set with $w_b\notin\mathcal K$.
Then there are an open set $\mathcal N$ with compact closure in $(\T^n\times\mathcal
U^\varrho)\setminus\mathcal K$ and, for every polynomial $\mathsf q$ on $\R^{2n-2}$, a
$C^\infty$ curve $u\mapsto\hat F^{\mathsf q}_u$, $|u|<u_{\mathsf q}$, in $Y$ with
$\hat F^{\mathsf q}_0=\hat F_0$, whose tangent $\hat P_{\mathsf q}=\partial_u\hat
F^{\mathsf q}_u|_{u=0}$ depends linearly on $\mathsf q$, such that
$\hat F^{\mathsf q}_u-\hat F_0$ vanishes outside a compact subset of\/ $\mathcal N$ for every
$u$, and:
\begin{enumerate}[label=\textup{(\alph*)},leftmargin=*]
\item for every $v\in\R^{2n-2}$ there is a polynomial $\mathsf q$ of degree $1$ with
$\partial_uR_{\hat F^{\mathsf q}_u,E_0}(y_0)|_{u=0}=v$;
\item for every $\mathfrak a\in\mathfrak{sp}$ there is a polynomial $\mathsf q$ of degree $2$
with $\partial_uR_{\hat F^{\mathsf q}_u,E_0}(y_0)|_{u=0}=0$ and $\partial_uD_yR_{\hat
F^{\mathsf q}_u,E_0}(y_0)|_{u=0}=\mathfrak a\,DR_{\hat F_0,E_0}(y_0)$.
\end{enumerate}
\end{lemma}

\begin{proof}
We write $\phi^s=\phi^s_{\hat F_0}$. \emph{Step~1: the box.} Let $\tilde M$ be the chart of
Lemma~\ref{lem:pv-chart} at $w_b$, with clock $\tilde t$ and the set $\tilde{\mathcal C}_0$.
Choose $\eps>0$ with $3\eps<\min(s_b,T_0-s_b)$ such that the arc
$C_2=\phi^{[s_b-2\eps,s_b+2\eps]}(w_0)$ lies in $\tilde{\mathcal C}_0\setminus\mathcal K$ and
$\tilde t$ (lifted along $C_2$) increases by less than $1/4$ along it. Let $t_0$, $t_1$ be the
values of $\tilde t$ at $\phi^{s_b-\eps}(w_0)$, $\phi^{s_b+\eps}(w_0)$, and let
$\tilde\Sigma_0=(\tilde M,t_0,\tilde{\mathsf D}_0)$, $\tilde\Sigma_1=(\tilde M,t_1,\tilde{\mathsf
D}_1)$ be clock sections through these points with small boxes. Along $C_2$ the clock is
strictly increasing, so $\phi^s(w_0)$ meets $\overline{\tilde\Sigma}_0$ for
$s\in[s_b-2\eps,s_b]$ only at $s=s_b-\eps$, and similarly for $\tilde\Sigma_1$.
Let $T_1'=\max(T_1,s_b+2\eps)<T_0$. Lemma~\ref{lem:pv-window} therefore applies to the
following window maps, with the indicated centre times and windows: $R_{\mathrm{in}}$ from
$\Sigma$ to $\tilde\Sigma_0$, time $s_b-\eps$, window $[s_b-2\eps,s_b]$; the transit
$T^{\mathrm{tr}}_{\hat F}$ from $\tilde\Sigma_0$ to $\tilde\Sigma_1$, time $2\eps$, window
$[\eps,3\eps]$; and
$R_{\mathrm{out}}$ from $\tilde\Sigma_1$ to $\Sigma'$, time $T_0-s_b-\eps$, window
$[T'_1-s_b-\eps,T_2-s_b-\eps]$, which corresponds to a part of $[T_1,T_2]$ and therefore
contains no other crossing of $\overline\Sigma'$, by \ref{pv-W2}. By
Lemma~\ref{lem:pv-chart}(d), for $(\hat F,E)$ near the centre the transit coincides near
$\tilde y_0=R_{\mathrm{in}}(y_0)$ with the transition map from $\tilde t=t_0$ to $\tilde
t=t_1$ of the reduced system of $(\hat F,E)$ in the chart $\tilde M$: the reduced solution
describes the orbit on the level, and it reaches $\tilde t=t_1$ at a time in the window, at a
point of $\tilde\Sigma_{1,\hat F,E}$. For $(\hat F,y,E)$ near the centre the sum of the three
times lies in
$(T_1,T_2)$ and the end point lies in $\Sigma'_{\hat F,E}$; by the uniqueness in
Lemma~\ref{lem:pv-window}(a),
\begin{equation}\label{eq:pv-compose}
 R_{\hat F,E}=R_{\mathrm{out},\hat F,E}\circ T^{\mathrm{tr}}_{\hat F}\circ
 R_{\mathrm{in},\hat F,E}\qquad
 \text{near }y_0 .
\end{equation}

\emph{Step~2: the set $\mathcal N$.} The compact set $K_{\mathrm{out}}=\phi^{[0,s_b-3\eps/2]}
(w_0)\cup\phi^{[s_b+3\eps/2,T_0]}(w_0)$ is disjoint from $\phi^{[s_b-\eps,s_b+\eps]}(w_0)$ by
the injectivity of $s\mapsto\phi^s(w_0)$ on $[0,T_0)$ (note $\phi^{T_0}(w_0)$ may equal $w_0$,
which is in $K_{\mathrm{out}}$ anyway). Choose an open neighbourhood $\mathcal O$ of
$K_{\mathrm{out}}\cup\mathcal K$ and an open neighbourhood $\mathcal N\subset\tilde{\mathcal
C}_0\cap(\T^n\times\mathcal U^\varrho)$ of $\phi^{[s_b-\eps,s_b+\eps]}(w_0)$ with compact closure
disjoint from $\mathcal O$, on which the lifted clock $\tilde t$ takes values within $1/4$ of
its value at $w_b$. By Lemma~\ref{lem:ch-arc} and the continuity of the times there is a
neighbourhood $V_1$ of $y_0$ such that for $y\in V_1$ the arc of $R_{\mathrm{in}}$ from
$\iota(y)$ lies in $\mathcal O$ for the times in $[0,s_b-3\eps/2]$ and in $\tilde{\mathcal C}_0$
afterwards; there the clock increases up to its value $t_0$ at the end, and it stays within
$1/2$ of $t_0$, so the arc does not meet $\mathcal N_\circ=\{w\in\mathcal N:\tilde t(w)\in
(t_0,t_1)\bmod1\}$. In the same way there is a neighbourhood $\tilde V_1$ of $\tilde
y_1=T^{\mathrm{tr}}_{\hat F_0}(\tilde y_0)$ such that the arcs of $R_{\mathrm{out}}$ from points
of $\tilde V_1$ do not meet $\mathcal N_\circ$.

\emph{Step~3: the probes.} For a polynomial $\mathsf q$ let $u\mapsto\hat F^{\mathsf q}_u$ be
the curve of \ref{pv-PB} for the chart $\tilde M$, the times $t_0<t_1$, the point $\tilde y_0$
and the neighbourhood $\mathcal N$. Let $Z_u$ be the compact set outside which
$\hat F^{\mathsf q}_u-\hat F_0$ vanishes; $Z_u\subset\mathcal N_\circ$. For small $|u|$ and $y$
near $y_0$, the arc of $R_{\mathrm{in}}$ for $\hat F_0$ lies in the open set
$\mathcal Y_u:=(\T^n\times D)\setminus Z_u$ on which $\hat F^{\mathsf q}_u=\hat F_0$, so by
Lemma~\ref{lem:pv-window}(d)
$R_{\mathrm{in},\hat F^{\mathsf q}_u,E_0}(y)=R_{\mathrm{in},\hat F_0,E_0}(y)$; likewise
$R_{\mathrm{out},\hat F^{\mathsf q}_u,E_0}=R_{\mathrm{out},\hat F_0,E_0}$ on $\tilde V_1$.
Writing $R_{\mathrm{in}}$, $R_{\mathrm{out}}$ for the maps of $(\hat F_0,E_0)$ and
$T^{\mathrm{tr}}_u$ for the transit of $(\hat F^{\mathsf q}_u,E_0)$, \eqref{eq:pv-compose}
gives for small $|u|$ and $y$ near $y_0$
\[
 R_{\hat F^{\mathsf q}_u,E_0}(y)=R_{\mathrm{out}}\bigl(T^{\mathrm{tr}}_u(R_{\mathrm{in}}(y))
 \bigr) .
\]
By \ref{pv-PB}, $\partial_uT^{\mathrm{tr}}_u|_{u=0}=X_{\mathsf q}\circ T^{\mathrm{tr}}_0$ near
$\tilde y_0$. With $\omega(y)=T^{\mathrm{tr}}_0(R_{\mathrm{in}}(y))$ we obtain, for $y$ near
$y_0$,
\begin{equation}\label{eq:pv-dR}
 \partial_uR_{\hat F^{\mathsf q}_u,E_0}(y)|_{u=0}=DR_{\mathrm{out}}(\omega(y))\,
 X_{\mathsf q}(\omega(y)) .
\end{equation}
The map $(u,y)\mapsto D_yR_{\hat F^{\mathsf q}_u,E_0}(y)$ is of class $C^1$ by
Lemma~\ref{lem:pv-window}(b) ($j=k=1$), and $\partial_uR$ exists; by
\cite[Theorem~9.41]{Rudin76}, applied to the components, $\partial_uD_yR=D_y\partial_uR$.

\emph{Step~4: the variations.} Let $\omega_0=\omega(y_0)$ and $A=DR_{\mathrm{out}}(\omega_0)$,
a symplectic matrix by Lemma~\ref{lem:pv-window}(c). (a) For $\mathsf q(\tilde y)=e\cdot
\tilde y$, $X_{\mathsf q}=cJe$ is constant, and \eqref{eq:pv-dR} gives
$\partial_uR(y_0)=cAJe$; as $e$ ranges over $\R^{2n-2}$ this ranges over $\R^{2n-2}$. (b) Let
$\mathfrak a\in\mathfrak{sp}$. Then $L=A^{-1}\mathfrak aA\in\mathfrak{sp}$, $S=-cJL$ is
symmetric, and for $\mathsf q(\tilde y)=\frac12(\tilde y-\omega_0)^tS(\tilde y-\omega_0)$ we
have $X_{\mathsf q}(\omega_0)=0$ and $DX_{\mathsf q}=cJS=L$. By \eqref{eq:pv-dR},
$\partial_uR(y_0)=0$, and differentiating \eqref{eq:pv-dR} at $y_0$, where the factor
$X_{\mathsf q}(\omega(y))$ vanishes,
\[
 \partial_uD_yR(y_0)=A\,L\,D\omega(y_0)=\mathfrak a\,A\,D\omega(y_0)=\mathfrak a\,DR_{\hat
 F_0,E_0}(y_0),
\]
because $DR_{\hat F_0,E_0}(y_0)=A\,D\omega(y_0)$ by \eqref{eq:pv-compose}; here
$R_{\mathrm{out}}$ is of class $C^2$ by Lemma~\ref{lem:pv-window}(b).
\end{proof}

\subsection{The polynomials \texorpdfstring{$P_j$}{P\_j}}\label{ss:pv-poly}

\begin{lemma}\label{lem:pv-poly}
Let $\zeta\in\C$, $|\zeta|=1$, and for a complex $(2n-2)\times(2n-2)$ matrix $A$ and $j\ge0$
let
\[
 P_j(A)=\partial_t^j\det\bigl(e^{tJ}A-\zeta\bigr)\big|_{t=0}.
\]
\begin{enumerate}[label=\textup{(\alph*)},leftmargin=*]
\item $P_j$ is a polynomial in the entries of $A$, and
$\frac d{ds}P_j(e^{sJ}A)|_{s=0}=P_{j+1}(A)$. Consequently, for every $C^1$ curve $s\mapsto
A_s$ with $A_0=A$ and $\partial_sA_s|_{s=0}=JA$ we have $\frac d{ds}P_j(A_s)|_{s=0}=
P_{j+1}(A)$.
\item If\/ $\dim_\C\ker(A-\zeta)\ge a$, then $P_j(A)=0$ for $0\le j<a$.
\item If\/ $M$ is a real symplectic matrix and $a=\dim_\C\ker(M-\zeta)\ge1$, then
$P_j(M)=0$ for $j<a$ and $P_a(M)\ne0$.
\end{enumerate}
\end{lemma}

\begin{proof}
Let $f_A(t)=\det(e^{tJ}A-\zeta)$, an entire function of $t$.

(a) The entries of $e^{tJ}A$ are linear combinations of the entries of $A$ with entire
coefficients, so every derivative of $f_A$ at $0$ is a polynomial in the entries of $A$.
Since $e^{tJ}e^{sJ}=e^{(t+s)J}$, $P_j(e^{sJ}A)=f_A^{(j)}(s)$, whose derivative at $s=0$ is
$f_A^{(j+1)}(0)=P_{j+1}(A)$. If $\partial_sA_s|_{s=0}=JA=\partial_s(e^{sJ}A)|_{s=0}$, the two
curves have the same tangent at $s=0$, and the derivatives of the polynomial $P_j$ along them
coincide.

(b) Write $e^{tJ}=I+tK(t)$ with $K(t)=\sum_{l\ge1}t^{l-1}J^l/l!$, so that $K(0)=J$. Let
$v_1,\dots,v_{2n-2}$ be a basis of\/ $\C^{2n-2}$ with $v_1,\dots,v_a\in\ker(A-\zeta)$, and
$V$ the matrix with these columns. For $i\le a$,
$(e^{tJ}A-\zeta)v_i=\zeta(e^{tJ}-I)v_i=t\zeta K(t)v_i$. By multilinearity of the determinant
in the columns,
\begin{equation}\label{eq:pv-fA}
\begin{gathered}
 f_A(t)\det V=t^a\zeta^a g_A(t),\\
 g_A(t)=\det\bigl(K(t)v_1,\dots,K(t)v_a,(e^{tJ}A-\zeta)v_{a+1},\dots,
 (e^{tJ}A-\zeta)v_{2n-2}\bigr),
\end{gathered}
\end{equation}
with $g_A$ entire. Hence $f_A^{(j)}(0)=0$ for $j<a$, and $f_A^{(a)}(0)=a!\,\zeta^a
g_A(0)/\det V$.

(c) Let now $v_1,\dots,v_a$ be a basis of\/ $\ker(M-\zeta)$. By (b) it suffices to show
$g_M(0)=\det(Jv_1,\dots,Jv_a,(M-\zeta)v_{a+1},\dots,(M-\zeta)v_{2n-2})\ne0$. Let
$\langle v,w\rangle=\bar v^tw$ be the Hermitian product. The range of $M-\zeta$ is the
orthogonal complement of\/ $\ker(M-\zeta)^*=\ker(M^t-\bar\zeta)$, because $M$ is real. From
$M^tJM=J$ we get $M^t=JM^{-1}J^{-1}$, so $M^tw=\bar\zeta w$ if and only if
$MJ^{-1}w=\bar\zeta^{-1}J^{-1}w=\zeta J^{-1}w$, using $|\zeta|=1$. Thus
$\ker(M^t-\bar\zeta)=J\ker(M-\zeta)=W$, the span of $Jv_1,\dots,Jv_a$, and the range of
$M-\zeta$ is $W^\perp$. The vectors $(M-\zeta)v_{a+1},\dots,(M-\zeta)v_{2n-2}$ span the range,
since $v_1,\dots,v_a$ span the kernel, so they form a basis of\/ $W^\perp$. As $W\cap
W^\perp=\{0\}$ and $\dim W+\dim W^\perp=2n-2$, the columns of $g_M(0)$ form a basis of\/
$\C^{2n-2}$, and $g_M(0)\ne0$.
\end{proof}

Note that (c) uses only the geometric multiplicity: the algebraic multiplicity of $\zeta$ may
be larger, and the Jordan blocks of $M$ play no role.

\subsection{Roots of unity}\label{ss:pv-P1}

\begin{definition}[P1 data]\label{def:pv-P1}
A \emph{P1 datum} at $(\hat F_0,E_0)$ is a tuple $(\gamma,\zeta,\Sigma,y_0,T_1,T_2)$, where
$\gamma$ is a cycle of\/ $\Reg_{\hat F_0,E_0}$ of minimal period $\tau$ which has the root of
unity $\zeta$ as a multiplier, $\Sigma$ is a clock section and $y_0\in\mathsf D$ is such that
$w_0=\iota_{\hat F_0,E_0}(y_0)\in\gamma$ and $\gamma\cap\overline\Sigma_{\hat
F_0,E_0}=\{w_0\}$, and $0<T_1\le\eps_0$, $\tau<T_2<2\tau$, with $\eps_0$ of
Lemma~\ref{lem:pv-cycle}. With the window map $R$ from $\Sigma$ to $\Sigma$ of
Lemma~\ref{lem:pv-cycle} its \emph{multiplicity} is
$a=\dim_\C\ker(DR_{\hat F_0,E_0}(y_0)-\zeta)$; $a\ge1$ by Lemma~\ref{lem:pv-cycle}(c).
\end{definition}

\begin{proposition}[chart for a root of unity]\label{prop:pv-P1}
Let $(\gamma,\zeta,\Sigma,y_0,T_1,T_2)$ be a P1 datum of multiplicity $a$, and
$M_0=DR_{\hat F_0,E_0}(y_0)$. Let $\Pi$ be the real part if\/ $\re P_a(M_0)\ne0$ and the
imaginary part otherwise. There are a neighbourhood $\hat U\times B\times J$ of\/ $(\hat
F_0,y_0,E_0)$ and probes $\hat P_1,\dots,\hat P_{2n-1}$ such that
\[
 \hat Q(\hat F,y,E)=\Bigl(R_{\hat F,E}(y)-y,\ \Pi\,P_{a-1}\bigl(DR_{\hat F,E}(y)\bigr)\Bigr)
 \in\R^{2n-2}\times\R
\]
is a route chart of order $2n-2$ with $\hat Q(\hat F_0,y_0,E_0)=0$ and the following
\emph{detection property}: for every $(\hat F,E)\in\hat U\times J$, every fixed point $y\in B$
of\/ $R_{\hat F,E}$ with $\dim_\C\ker(DR_{\hat F,E}(y)-\zeta)\ge a$ is a zero of\/ $\hat
Q(\hat F,\cdot,E)$. For every fixed point $y\in B$ the orbit of\/ $\iota_{\hat F,E}(y)$ is a
cycle of\/ $\Reg_{\hat F,E}$ of minimal period $T(\hat F,y,E)$ whose multipliers are the
eigenvalues of $DR_{\hat F,E}(y)$.
\end{proposition}

\begin{proof}
Let $\hat U\times V\times J$ be the neighbourhood of Lemma~\ref{lem:pv-cycle}(b). Here $DR$ is
written in the coordinates $y=(x,z)$ of $\Sigma$, both at the source and at the target, and it
is symplectic with respect to the matrix $J$ used in the definition of $P_j$
(Lemma~\ref{lem:pv-window}(c)). Since $R$ and $D_yR$ are regular
(Lemma~\ref{lem:pv-window}(b) with $j=k=1$) and $P_{a-1}$ is a polynomial, $\hat Q$ is
regular. By Lemma~\ref{lem:pv-window}(d) it satisfies the locality (R1). By
Lemma~\ref{lem:pv-poly}(c), $P_{a-1}(M_0)=0\ne P_a(M_0)$; with $R(y_0)=y_0$ this gives $\hat
Q(\hat F_0,y_0,E_0)=0$, and $\Pi P_a(M_0)\ne0$ by the choice of $\Pi$ (if $\zeta$ is real,
$P_a(M_0)$ is real and $\Pi=\re$).

\emph{Rank at the centre.} The map $s\mapsto\phi^s_{\hat F_0}(w_0)$ is injective on $[0,\tau)$,
because $\tau$ is the minimal period. Apply Lemma~\ref{lem:pv-box} with $\Sigma'=\Sigma$,
$T_0=\tau$, $s_b=\tau/2$ and $\mathcal K=\varnothing$. By (a) of that lemma there are
polynomials $\mathsf q_1,\dots,\mathsf q_{2n-2}$ of degree one for which the vectors
$\partial_uR_{\hat F^{\mathsf q_\nu}_u,E_0}(y_0)$ form a basis of\/ $\R^{2n-2}$. By (b),
applied to $\mathfrak a=J\in\mathfrak{sp}$, there is a quadratic polynomial
$\mathsf q_{2n-1}$ with $\partial_uR_{\hat F^{\mathsf q_{2n-1}}_u,E_0}(y_0)=0$ and
$\partial_uDR_{\hat F^{\mathsf q_{2n-1}}_u,E_0}(y_0)=JM_0$. Let
$\hat P_\nu=\hat P_{\mathsf q_\nu}$; they vanish outside the compact set
$\overline{\mathcal N}\subset\T^n\times\mathcal U^\varrho$ of Lemma~\ref{lem:pv-box}.
By Lemma~\ref{lem:rc-regular}\,(d), $\dvar\hat Q(\hat F_0,y_0,E_0)[\hat P_\nu]=\partial_u\hat
Q(\hat F^{\mathsf q_\nu}_u,y_0,E_0)|_{u=0}$. For $\nu\le2n-2$ the first $2n-2$ components of
these vectors form a basis of\/ $\R^{2n-2}$. For $\nu=2n-1$ the first components vanish, and by
Lemma~\ref{lem:pv-poly}(a), applied to the curve
$u\mapsto DR_{\hat F^{\mathsf q_{2n-1}}_u,E_0}(y_0)$,
the last component is $\Pi P_a(M_0)\ne0$. The $(2n-1)\times(2n-1)$ matrix of these variations
is block triangular with invertible diagonal blocks, so (R2) holds at the centre. The first
variations and $D_y\hat Q$ are continuous (Lemma~\ref{lem:rc-regular}), and surjectivity of a
linear map depending continuously on a point is an open condition (a minor of maximal order is
nonzero); so (R2) holds on a smaller neighbourhood $\hat U\times B\times J$.

\emph{Detection.} If $R_{\hat F,E}(y)=y$ and $\dim_\C\ker(DR_{\hat F,E}(y)-\zeta)\ge a$, then
$P_{a-1}(DR_{\hat F,E}(y))=0$ by Lemma~\ref{lem:pv-poly}(b), so $\hat Q(\hat F,y,E)=0$. The
last statement is Lemma~\ref{lem:pv-cycle}(c).
\end{proof}

\subsection{Actions}\label{ss:pv-P2}

\begin{lemma}[continuation of a cycle and its action]\label{lem:pv-action}
Let $\gamma$, $\Sigma$, $y_0$, $T_1$, $T_2$ be as in Lemma~\textup{\ref{lem:pv-cycle}}, and
assume that $1$ is not a multiplier of $\gamma$. There are a neighbourhood $\hat U\times
V\times J$ of\/ $(\hat F_0,y_0,E_0)$ and a map $y_*:\hat U\times J\to V$, $k$-regular for
$k\le b-2$, such that $y_*(\hat F,E)$ is the only fixed point of\/ $R_{\hat F,E}$ in $V$, and
the orbit $\gamma_{\hat F,E}$ of\/ $w_*(\hat F,E)=\iota_{\hat F,E}(y_*(\hat F,E))$ is a
cycle of\/ $\Reg_{\hat F,E}$ of minimal period $\tau(\hat F,E)=T(\hat F,y_*(\hat F,E),E)$, with
$\gamma_{\hat F_0,E_0}=\gamma$. The action $\mathcal A(\hat F,E)=\mathcal A(\gamma_{\hat F,E})$
is regular, and
\begin{equation}\label{eq:pv-action}
 \dvar\mathcal A(\hat F,E)[\hat P]=-\int_0^{\tau(\hat F,E)}\hat P\bigl(\phi^t_{\hat F}(w_*(\hat
 F,E))\bigr)\,dt\qquad(\hat P\in Y).
\end{equation}
\end{lemma}

\begin{proof}
By Lemma~\ref{lem:pv-cycle}(c), $1$ is not an eigenvalue of $DR_{\hat F_0,E_0}(y_0)$, so the
implicit function theorem, applied to $R_{\hat F,E}(y)-y$, which is $k$-regular with one space
derivative for $k\le b-2$, gives $y_*$ and the uniqueness in a neighbourhood $V$; the
statement on $\gamma_{\hat F,E}$ is Lemma~\ref{lem:pv-cycle}(c). Write $w_*$, $\tau$ for the
values at $(\hat F,E)$. Since the cycle is described once in the time $\tau$,
\[
 \mathcal A(\hat F,E)=\tau\int_0^1\bigl(p\cdot\partial_p(H+\hat F)\bigr)\bigl(\phi^{v\tau}_{\hat
 F}(w_*)\bigr)\,dv ,
\]
and the integrand is a regular function of\/ $(\hat F,E,v)$; along a $C^\infty$ curve in
$\hat U$ we may differentiate under the integral sign, so $\mathcal A$ is regular.

Fix $(\hat F,E)$ and $\hat P\in Y$, let $\hat F_u=\hat F+u\hat P$, and let $w_u$, $\tau_u$ be
the values of $w_*$, $\tau$ at $(\hat F_u,E)$. Put $\Gamma(u,v)=\phi^{v\tau_u}_{\hat F_u}(w_u)$
for $v\in[0,1]$ and small $|u|$, computed in a lift to $\R^n\times D$; then
$\Gamma(u,1)-\Gamma(u,0)$ is a constant vector in $\Z^n\times\{0\}$, and
$\mathcal A(\hat F_u,E)=\int_0^1p(\Gamma)\cdot\partial_v\theta(\Gamma)\,dv$, where we write
$\Gamma=(\theta(\Gamma),p(\Gamma))$. The map $\Gamma$ is of class $C^1$, and
$\partial_v\Gamma=\tau_uX_{\hat F_u}(\Gamma)$ is of class $C^1$ in $(u,v)$, because $X_{\hat F}$
is regular. By \cite[Theorem~9.41]{Rudin76}, $\partial_v\partial_u\Gamma$ exists and equals
$\partial_u\partial_v\Gamma$. Differentiating under the integral sign and integrating by parts
in $v$, the boundary terms cancel because $\partial_u\Gamma(u,1)=\partial_u\Gamma(u,0)$, and we
get
\[
 \partial_u\mathcal A(\hat F_u,E)=\int_0^1\bigl(\partial_up(\Gamma)\cdot\partial_v\theta(\Gamma)
 -\partial_vp(\Gamma)\cdot\partial_u\theta(\Gamma)\bigr)dv
 =\int_0^1\Omega(\partial_u\Gamma,\partial_v\Gamma)\,dv .
\]
By \eqref{eq:pv-iX}, $\Omega(\partial_u\Gamma,\partial_v\Gamma)=\tau_u\,d(H+\hat F_u)
(\partial_u\Gamma)$. Differentiating the identity $(H+\hat F_u)(\Gamma(u,v))=E$ in $u$ we get
$d(H+\hat F_u)(\partial_u\Gamma)=-\hat P(\Gamma)$. Hence
$\partial_u\mathcal A(\hat F_u,E)=-\tau_u\int_0^1\hat P(\Gamma(u,v))\,dv$, which at $u=0$ is
\eqref{eq:pv-action}.
\end{proof}

\begin{definition}[P2 data]\label{def:pv-P2}
A \emph{P2 datum} at $(\hat F_0,E_0)$ consists of two different cycles $\gamma\ne\gamma'$ of\/
$\Reg_{\hat F_0,E_0}$, neither of which has the multiplier $1$, positive integers $k,k'$ with
$k\mathcal A(\gamma)=k'\mathcal A(\gamma')$, and data $(\Sigma,y_0,T_1,T_2)$ for $\gamma$ and
$(\Sigma^\sharp,y^\sharp_0,T^\sharp_1,T^\sharp_2)$ for $\gamma'$ as in
Lemma~\ref{lem:pv-cycle}.
\end{definition}

\begin{proposition}[chart for equal actions]\label{prop:pv-P2}
For a P2 datum let $\gamma_{\hat F,E}$, $\gamma'_{\hat F,E}$ be the continuations of
Lemma~\textup{\ref{lem:pv-action}}, defined on $\hat U\times J$, with the neighbourhoods $V$,
$V^\sharp$ of the fixed points. Let $\hat P\in Y$ be a function of class $C^\infty$ with
compact support in $\T^n\times\mathcal U^\varrho$ which does not meet $\gamma'$, with
$\hat P\ge0$ and $\hat P>0$ at some point of $\gamma$. Then, after shrinking $\hat U\times J$,
\[
 \hat Q(\hat F,E)=k\,\mathcal A(\gamma_{\hat F,E})-k'\mathcal A(\gamma'_{\hat F,E})
\]
with the probe $\hat P$ is a route chart of order $0$ with $\hat Q(\hat F_0,E_0)=0$. Detection
property: if for $(\hat F,E)\in\hat U\times J$ the window maps have fixed points $y\in V$,
$y^\sharp\in V^\sharp$ whose cycles $\gamma_y$, $\gamma^\sharp_{y^\sharp}$ satisfy
$k\mathcal A(\gamma_y)=k'\mathcal A(\gamma^\sharp_{y^\sharp})$, then $\hat Q(\hat F,E)=0$.
\end{proposition}

\begin{proof}
Two different periodic orbits are disjoint, so $\gamma\not\subset\gamma'$ and a function
$\hat P$ as required exists. $\hat Q$ is regular by Lemma~\ref{lem:pv-action}, vanishes at the
centre, and is local: if\/ $\hat F=\hat F'$ on $\T^n\times\mathcal U^\varrho$, then $R_{\hat
F,E}=R_{\hat F',E}$ by Lemma~\ref{lem:pv-window}(d), so the fixed points in $V$ and the cycles
coincide, and so do the actions; the same holds for $\gamma'$. By \eqref{eq:pv-action},
\[
 \dvar\hat Q(\hat F_0,E_0)[\hat P]=-k\int_0^\tau\hat P(\phi^t_{\hat F_0}(w_0))\,dt
 +k'\int_0^{\tau'}\hat P(\phi^t_{\hat F_0}(w_0^\sharp))\,dt<0,
\]
since the second integral vanishes and the first integrand is nonnegative, continuous and
positive somewhere on $\gamma$. By continuity of the first variation the rank condition holds
on a smaller neighbourhood. If the window maps have fixed points $y\in V$, $y^\sharp\in
V^\sharp$, then $y=y_*(\hat F,E)$ and $y^\sharp=y^\sharp_*(\hat F,E)$ by uniqueness, so
$\gamma_y=\gamma_{\hat F,E}$, $\gamma^\sharp_{y^\sharp}=\gamma'_{\hat F,E}$, and the equality of
the weighted actions is $\hat Q(\hat F,E)=0$.
\end{proof}

\subsection{Local invariant manifolds}\label{ss:pv-discs}
Let $\ell^\infty_d$ be the Banach space of bounded sequences $\mathsf z=(\mathsf z_l)_{l\ge0}$
in $\R^d$ with the norm $|\mathsf z|_\infty=\sup_l|\mathsf z_l|$ (for some norm on $\R^d$).

\begin{lemma}[substitution operators]\label{lem:pv-subst}
Let $G\subset\R^q$ and $O\subset\R^d$ be open, $f:G\times O\to\R^{d'}$ a map of class $C^2$,
and $O'\subset O$ an open set with compact closure in $O$. Let\/ $\mathcal O$ be the set of the
$\mathsf z\in\ell^\infty_d$ for which there is $\eps>0$ with $\{y:|y-\mathsf z_l|\le\eps\}
\subset O'$ for all $l$. Then $\mathcal O$ is open, and $\mathfrak f(e,\mathsf z)=(f(e,\mathsf
z_l))_{l\ge0}$ defines a map $G\times\mathcal O\to\ell^\infty_{d'}$ of class $C^2$, with
$D\mathfrak f(e,\mathsf z)(\epsilon,\mathsf w)=(D_ef(e,\mathsf z_l)\epsilon+D_yf(e,\mathsf
z_l)\mathsf w_l)_l$.
\end{lemma}

\begin{proof}
If\/ $\mathsf z\in\mathcal O$ with $\eps$, then $\mathsf z'\in\mathcal O$ with $\eps/2$ when
$|\mathsf z'-\mathsf z|_\infty<\eps/2$. Fix $(e,\mathsf z)\in G\times\mathcal O$ and a compact
ball $G_1\subset G$ around $e$. On the compact set $K=G_1\times\overline{O'}$ the derivative
$Df$ is uniformly continuous, with a modulus of continuity $\varpi$. For $e+\epsilon\in G_1$
and $|\mathsf w|_\infty<\eps$ the segments from $(e,\mathsf z_l)$ to $(e+\epsilon,\mathsf
z_l+\mathsf w_l)$ lie in $K$, and
\[
 \bigl|f(e+\epsilon,\mathsf z_l+\mathsf w_l)-f(e,\mathsf z_l)-Df(e,\mathsf z_l)(\epsilon,\mathsf
 w_l)\bigr|\le\varpi(|\epsilon|+|\mathsf w|_\infty)\,(|\epsilon|+|\mathsf w|_\infty)
\]
uniformly in $l$. So $\mathfrak f$ is differentiable, with the stated derivative, which is a
bounded operator, and $\|D\mathfrak f(e',\mathsf z')-D\mathfrak f(e,\mathsf z)\|\le
\varpi(|e'-e|+|\mathsf z'-\mathsf z|_\infty)$; thus $\mathfrak f$ is of class $C^1$. The same
argument applied to the $C^1$ map $Df$ shows that $(e,\mathsf z)\mapsto(Df(e,\mathsf z_l))_l$,
with values in the bounded sequences of linear maps, is of class $C^1$; composing with the
continuous bilinear map which applies such a sequence to $(\epsilon,\mathsf w)$ we see that
$D\mathfrak f$ is of class $C^1$, so $\mathfrak f$ is of class $C^2$.
\end{proof}

\begin{lemma}[local invariant manifolds with parameters]\label{lem:pv-disc}
Let $V\subset\R^{d}$ be open, $y_0\in V$, and let $R:\hat U\times V\times J\to\R^d$,
$(\hat F,y,E)\mapsto R_{\hat F,E}(y)$, be $2$-regular, with $R_{\hat F_0,E_0}(y_0)=y_0$ and
$\mathsf L=DR_{\hat F_0,E_0}(y_0)$ without eigenvalues on the unit circle. Let\/ $\mathsf E^s$,
$\mathsf E^u$ be the real sums of the generalized eigenspaces of\/ $\mathsf L$ for the
eigenvalues of modulus $<1$, $>1$, and write $y=y_0+s+u$ with $s\in\mathsf E^s$, $u\in\mathsf
E^u$. There are norms on $\mathsf E^s$, $\mathsf E^u$, with $|s+u|=\max(|s|,|u|)$, and
$r_0>0$ such that for every $r\in(0,r_0]$ there is a neighbourhood $\hat U_r\times J_r$ of\/
$(\hat F_0,E_0)$ with the following properties, where
$\mathsf B_r=\{y_0+s+u:|s|\le r,|u|\le r\}$, $D^u_r=\{u:|u|<r\}$, $D^s_r=\{s:|s|<r\}$.
\begin{enumerate}[label=\textup{(\alph*)},leftmargin=*]
\item $R_{\hat F,E}$ has exactly one fixed point $y_*(\hat F,E)$ in $\mathsf B_{3r}$; it lies in
$\mathsf B_{r/2}$, and $y_*$ is $2$-regular.
\item Let\/ $\mathsf W^u_{\hat F,E}$ be the set of the points $y\in\mathsf B_r$ for which there
is a sequence $(y_{-l})_{l\ge0}$ in $\mathsf B_r$ with $y_{-0}=y$ and $R_{\hat
F,E}(y_{-l-1})=y_{-l}$ for all $l$. Then $\mathsf W^u_{\hat F,E}=\{y_0+g_{\hat F,E}(u)+u:\
|u|\le r\}$ for a map $g_{\hat F,E}$ with values in $D^s_{r/2}$; for $y\in\mathsf W^u_{\hat
F,E}$ the sequence is unique and converges to $y_*(\hat F,E)$; for two points with the
coordinates $u,u'$ the sequences satisfy $\sup_l|y_{-l}-y'_{-l}|\le\frac43|u-u'|$, and
$|g_{\hat F,E}(u)-g_{\hat F,E}(u')|\le\frac13|u-u'|$. The map $(\hat F,E,u)\mapsto g_{\hat
F,E}(u)$ is $2$-regular on $\hat U_r\times J_r\times D^u_r$; in particular $g$ and $D_ug$ are
regular.
\item The same holds for the set\/ $\mathsf W^s_{\hat F,E}$ of the points $y\in\mathsf B_r$
for which the sequence $y_l=R^l_{\hat F,E}(y)$ is defined and lies in $\mathsf B_r$ for all
$l\ge0$: $\mathsf W^s_{\hat F,E}=\{y_0+s+h_{\hat F,E}(s):|s|\le r\}$, with $h$ as $g$.
\end{enumerate}
If\/ $\mathsf L$ is symplectic, then $\dim\mathsf E^s=\dim\mathsf E^u=d/2$.
\end{lemma}

\begin{proof}
\emph{Constants.} Let $\mathsf A_s$, $\mathsf A_u$ be the restrictions of\/ $\mathsf L$ to
$\mathsf E^s$, $\mathsf E^u$. As in the proof of Lemma~\ref{lem:ch-box} there are norms and
$\lambda\in(0,1)$ with $\|\mathsf A_s\|\le\lambda$, $\|\mathsf A_u^{-1}\|\le\lambda$. Put
$\delta=(1-\lambda)^2/4$. Let
\[
 N_{\hat F,E}(s+u)=R_{\hat F,E}(y_0+s+u)-y_0-\mathsf L(s+u)=(N^s,N^u)\in\mathsf E^s\times
 \mathsf E^u .
\]
Choose $r_0$ with $\mathsf B_{3r_0}\subset V$ and $\|DN_{\hat F_0,E_0}\|\le\delta/2$ on
$\mathsf B_{3r_0}$ (operator norms for the max norm). For $r\le r_0$, by continuity of $R$
and $DR$ and compactness of\/ $\mathsf B_{3r}$, there is $\hat U_r\times J_r$ on which
$\|DN_{\hat F,E}\|\le\delta$ on $\mathsf B_{3r}$ and $|N_{\hat F,E}(0)|\le\delta r$; then
$|N(\mathsf y)|\le\delta r+\delta|\mathsf y|$ and $|N(\mathsf y)-N(\mathsf y')|\le\delta|\mathsf
y-\mathsf y'|$ on $\mathsf B_{3r}-y_0$. We write points of $\mathsf B_{3r}$ through their
coordinates $\mathsf y=s+u$.

(a) If $\mathsf y,\mathsf y'$ are fixed points in $\mathsf B_{3r}$ and $\Delta=\mathsf
y-\mathsf y'$, then $\Delta^s=\mathsf A_s\Delta^s+\Delta N^s$ and
$\Delta^u=\mathsf A_u^{-1}(\Delta^u-\Delta N^u)$, so $|\Delta^s|\le\lambda|\Delta^s|+\delta
|\Delta|$, $|\Delta^u|\le\lambda|\Delta^u|+\lambda\delta|\Delta|$, and $|\Delta|\le\delta
|\Delta|/(1-\lambda)\le|\Delta|/4$; so $\Delta=0$. Since $\mathsf L-I$ is invertible, the
implicit function theorem gives a $2$-regular fixed point $y_*$ near $y_0$; shrinking $\hat
U_r\times J_r$ we get $y_*\in\mathsf B_{r/2}$.

(b) A sequence $\mathsf z=(\mathsf z_l)$, $\mathsf z_l=s_l+u_l$, in $\mathsf B_r-y_0$ satisfies
$R(y_0+\mathsf z_{l+1})=y_0+\mathsf z_l$ for all $l$ and $u_0=u$ if and only if
$\mathsf z=\Theta_u(\mathsf z)$, where
\[
 \Theta_u(\mathsf z)_l=\Bigl(\sum_{i\ge l}\mathsf A_s^{i-l}N^s(\mathsf z_{i+1}),\
 \mathsf A_u^{-l}u-\sum_{i=1}^{l}\mathsf A_u^{-(l-i+1)}N^u(\mathsf z_i)\Bigr) .
\]
Indeed, the equations are $s_l=\mathsf A_ss_{l+1}+N^s(\mathsf z_{l+1})$ and
$u_{l}=\mathsf A_u^{-1}(u_{l-1}-N^u(\mathsf z_{l}))$; the second one, with $u_0=u$, is
equivalent to the $u$-component of $\mathsf z=\Theta_u(\mathsf z)$, and iterating the first one
$m$ times gives $s_l=\mathsf A_s^ms_{l+m}+\sum_{i=l}^{l+m-1}\mathsf A_s^{i-l}N^s(\mathsf
z_{i+1})$, where $\mathsf A_s^ms_{l+m}\to0$ for bounded sequences; conversely the series
satisfies the first equation. Let $Z_r$ be the closed set of the sequences in $\mathsf B_r-y_0$
and $|u|\le r$. For $\mathsf z\in Z_r$: $|\Theta_u(\mathsf z)^s_l|\le2\delta
r/(1-\lambda)\le r/2$; $|\Theta_u(\mathsf z)^u_0|=|u|\le r$; and for $l\ge1$,
$|\Theta_u(\mathsf z)^u_l|\le\lambda r+2\lambda\delta r/(1-\lambda)\le r$. Moreover
$|\Theta_u(\mathsf z)-\Theta_u(\mathsf z')|_\infty\le\delta|\mathsf z-\mathsf
z'|_\infty/(1-\lambda)\le|\mathsf z-\mathsf z'|_\infty/4$, and this holds on the convex set of
all sequences in $\mathsf B_{3r}-y_0$. Thus $\Theta_u$ is a contraction of $Z_r$ and has a unique
fixed point $\mathsf z(u)\in Z_r$, which is also the only fixed point among the sequences in
$\mathsf B_{3r}-y_0$. This proves the description of $\mathsf W^u$ with
$g(u)=\mathsf z(u)^s_0\in D^s_{r/2}$ and the uniqueness of the sequence. Since
$|\Theta_u(\mathsf z)-\Theta_{u'}(\mathsf z)|_\infty\le|u-u'|$, we get $|\mathsf z(u)-\mathsf
z(u')|_\infty\le|u-u'|+\frac14|\mathsf z(u)-\mathsf z(u')|_\infty$, which gives the bound
$\frac43|u-u'|$, and then $|g(u)-g(u')|\le\frac14\cdot\frac43|u-u'|$.

\emph{Convergence.} Let $\mathsf z,\mathsf z'$ be two backward sequences in $Z_r$ (for
instance $\mathsf z'$ constant, equal to $y_*-y_0$), $\mathsf w=\mathsf z-\mathsf z'$, and
$D_m=\sup_{l\ge m}|\mathsf w_l|$. The shifted sequences $(\mathsf z_{m+l})_l$ are again backward
sequences, so by the formula for $\Theta_u$, for $l\ge m+i$, $|\mathsf w^s_l|\le\delta
D_m/(1-\lambda)$ and $|\mathsf w^u_l|\le\lambda^{i}|\mathsf w^u_m|+\lambda\delta
D_m/(1-\lambda)$. Hence $D_{m+i}\le2r\lambda^i+D_m/4$, and the nonincreasing limit $D_\infty$
of $D_m$ satisfies $D_\infty\le D_\infty/4$; so $\mathsf z_l-\mathsf z'_l\to0$.

\emph{Regularity.} Let $\gamma:G\to\hat U_r$ be a $C^\infty$ map, $G\subset\R^q$ open, and
$f(e,E,\mathsf y)=N_{\gamma(e),E}(\mathsf y)$, a $C^2$ map on $G\times J_r\times(V-y_0)$,
because $R$ is $2$-regular. Let $\mathfrak f$ be the substitution operator of
Lemma~\ref{lem:pv-subst} with $O'$ the interior of\/ $\mathsf B_{3r}-y_0$; then
$Z_r\subset\mathcal O$. We have $\Theta_u(\mathsf z)=\mathcal Bu+\mathcal S\mathfrak
f(e,E,\mathsf z)$, where $(\mathcal Bu)_l=(0,\mathsf A_u^{-l}u)$ and $\mathcal S$ is the
bounded linear operator on $\ell^\infty$ given by the sums, including the shift of indices,
in the formula for $\Theta_u$; $\|\mathcal B\|\le1$,
$\|\mathcal S\|\le1/(1-\lambda)$. So $(e,E,u,\mathsf z)\mapsto\mathsf z-\Theta_u(\mathsf z)$ is
of class $C^2$ on $G\times J_r\times\mathsf E^u\times\mathcal O$, and its derivative in
$\mathsf z$ is $I-\mathcal SD_{\mathsf z}\mathfrak f$, with $\|\mathcal SD_{\mathsf z}
\mathfrak f\|\le\delta/(1-\lambda)\le1/4$, hence invertible. By the implicit function theorem
in Banach spaces \cite[Chapter~I, \S5]{Lang99}, near every point $(e_1,E_1,u_1)$ with
$|u_1|<r$ there is a $C^2$ solution $\tilde{\mathsf z}(e,E,u)$ close to $\mathsf
z(u_1)\in\mathcal O$; it lies in $\mathcal O$, in particular among the sequences in $\mathsf
B_{3r}-y_0$, so it equals the unique fixed point $\mathsf z(u)$ there. Hence $(e,E,u)\mapsto
g_{\gamma(e),E}(u)$ is of class $C^2$, i.e. $g$ is $2$-regular, and $g$, $D_ug$ are regular.

(c) The forward sequences $\mathsf z_l$ are the fixed points of
\[
 \Theta^+_s(\mathsf z)_l=\Bigl(\mathsf A_s^ls+\sum_{i=0}^{l-1}\mathsf A_s^{l-1-i}N^s(\mathsf
 z_i),\ -\sum_{i\ge l}\mathsf A_u^{-(i-l+1)}N^u(\mathsf z_i)\Bigr),
\]
and the same estimates apply.

Finally, if\/ $\mathsf L$ is symplectic, the argument of \ref{chD3} shows that $\mathsf E^s$
and $\mathsf E^u$ are isotropic, so both have dimension $d/2$.
\end{proof}

We apply Lemma~\ref{lem:pv-disc} to the window map $R$ of Lemma~\ref{lem:pv-cycle} for a
hyperbolic cycle $\gamma$, with $d=2n-2$; it is $2$-regular by Lemma~\ref{lem:pv-window}(b) as
$b\ge3$, and $DR_{\hat F_0,E_0}(y_0)$ is hyperbolic and symplectic by
Lemmas~\ref{lem:pv-cycle}(c) and~\ref{lem:pv-window}(c). So $\mathsf W^u_{\hat F,E}$ and
$\mathsf W^s_{\hat F,E}$ are graphs over balls of dimension $n-1$, and their tangent spaces are
the graphs of $D_ug_{\hat F,E}$ and $D_sh_{\hat F,E}$. We call them the local unstable and stable
manifolds in the box $\mathsf B_r$ (for $r\le r_0$, and $r$ so small that $\mathsf B_r\subset
V$, the domain of Lemma~\ref{lem:pv-cycle}(b)). The next lemma relates them to the sets
$W^u_\Reg(\gamma)$, $W^s_\Reg(\gamma)$ and to the spaces $E^u_x$, $E^s_x$ of
Lemma~\ref{lem:ch-local}.

\begin{lemma}[tails and tangent spaces]\label{lem:pv-tail}
Let $\gamma$ be a hyperbolic cycle of\/ $\Reg_{\hat F_0,E_0}$ with data $(\Sigma,y_0,T_1,T_2)$
as in Lemma~\textup{\ref{lem:pv-cycle}}, let $r$ be as above, and write $R$, $\iota$, $\mathsf
W^u$, $\mathsf W^s$ for the objects of $(\hat F_0,E_0)$.
\begin{enumerate}[label=\textup{(\alph*)},leftmargin=*]
\item For every neighbourhood\/ $\mathsf V\subset V$ of $y_0$, every $T_*\ge0$ and every
$x\in W^u_\Reg(\gamma)$ there are times $T_*\le t^-_0<t^-_1<\dots$ and points
$y_{-l}\in\mathsf V$ with $\phi^{-t^-_l}(x)=\iota(y_{-l})$ and $R(y_{-l-1})=y_{-l}$ for all
$l$. If\/ $\mathsf V\subset\mathsf B_r$, then $y_{-0}\in\mathsf W^u$.
\item For every such $\mathsf V$, $T_*$ and every $x\in W^s_\Reg(\gamma)$ there are times
$T_*\le t^+_0<t^+_1<\dots$ and points $y_{+l}\in\mathsf V$ with
$\phi^{t^+_l}(x)=\iota(y_{+l})$ and $R(y_{+l})=y_{+l+1}$ for all $l$. If\/
$\mathsf V\subset\mathsf B_r$, then $y_{+0}\in\mathsf W^s$.
\item $\iota(\mathsf W^u)\subset W^u_\Reg(\gamma)$ and $\iota(\mathsf W^s)\subset
W^s_\Reg(\gamma)$.
\item There is a neighbourhood\/ $\mathsf V_*$ of $y_0$ such that
$E^u_{\iota(y)}=\R X_{\hat F_0}(\iota(y))\oplus D\iota(y)T_y\mathsf W^u$ for $y\in\mathsf
W^u\cap\mathsf V_*$, and $E^s_{\iota(y)}=\R X_{\hat F_0}(\iota(y))\oplus D\iota(y)T_y\mathsf
W^s$ for $y\in\mathsf W^s\cap\mathsf V_*$.
\end{enumerate}
\end{lemma}

\begin{proof}
We write $\phi^t=\phi^t_{\hat F_0}$ and $\overline\Sigma=\overline\Sigma_{\hat F_0,E_0}$.

(a) Let $\mathsf V_1\subset\mathsf V$ be an open neighbourhood of $y_0$. \emph{Claim:} there
is an open neighbourhood\/ $\mathcal U\subset\Reg_{\hat F_0,E_0}$ of $\gamma$ such that every
$q\in\mathcal U$ has $\phi^{-\vartheta}(q)\in\iota(\mathsf V_1)$ for some
$\vartheta\in(0,\tau+1)$, and $\mathcal U\cap\overline\Sigma\subset\iota(\mathsf V_1)$. The
map $(t,y)\mapsto\phi^t(\iota(y))$ is a local diffeomorphism near $\{0\}\times\mathsf V_1$
(Lemma~\ref{lem:pv-section}(a)), so the set $O_+=\{\phi^t(\iota(y)):y\in\mathsf V_1,
0<t<\eps\}$ contains a neighbourhood of\/ $\phi^{\eps/2}(w_0)$ for small $\eps\in(0,1)$. For
$p\in\gamma$ choose $s_p\in[0,\tau)$ with $\phi^{-s_p}(p)=\phi^{\eps/2}(w_0)$; by
Lemma~\ref{lem:ch-arc} there is an open $\mathcal P_p\ni p$ with
$\phi^{-s_p}(\mathcal P_p)\subset O_+$, so for $q\in\mathcal P_p$ we have
$\phi^{-s_p-t}(q)\in\iota(\mathsf V_1)$ for some $t\in(0,\eps)$. Finitely many $\mathcal P_p$
cover $\gamma$. The compact set $\overline\Sigma\setminus\iota(\mathsf V_1)$ is disjoint from
$\gamma$, because $\gamma\cap\overline\Sigma=\{w_0\}$. So we may take for $\mathcal U$ the set
of the points of the union of these $\mathcal P_p$ whose distance to $\gamma$ is smaller than
the distance from $\gamma$ to $\overline\Sigma\setminus\iota(\mathsf V_1)$ and to the
complement of\/ $\Reg$. This proves the claim.

Let $x\in W^u_\Reg(\gamma)$ and $t'\ge T_*$ with $\phi^{-t}(x)\in\mathcal U$ for $t\ge t'$. The
set $C$ of the times $t\ge t'$ with $\phi^{-t}(x)\in\overline\Sigma$ is discrete (each crossing
is transversal, Lemma~\ref{lem:pv-section}(a)), it is unbounded with gaps $<\tau+1$ by the claim,
and by the claim $\phi^{-t}(x)\in\iota(\mathsf V_1)$ for $t\in C$. Let $t\in C$ with
$\phi^{-t}(x)=\iota(y)$. By Lemma~\ref{lem:pv-cycle}(b) the forward orbit of $\iota(y)$ meets
$\overline\Sigma$ for the first time at the time $T(y)\in(T_1,T_2)$, at $\iota(R(y))$. Let
$t^-_0<t^-_1<\dots$ be the elements of $C\cap[t'+T_2,\infty)$, and
$\phi^{-t^-_l}(x)=\iota(y_{-l})$. For $l\ge0$ the next crossing after $\phi^{-t^-_{l+1}}(x)$
happens at the backward time $t^-_{l+1}-T(y_{-l-1})\ge t'$, so it belongs to $C$, and it is the
largest element of $C$ below $t^-_{l+1}$, which is $t^-_l$. Hence $R(y_{-l-1})=y_{-l}$, all
$y_{-l}$ lie in $\mathsf V_1$, and if\/ $\mathsf V\subset\mathsf B_r$, then
$y_{-0}\in\mathsf W^u$ by definition.

(b) The same argument with the forward orbit; the next crossing after $\phi^{t^+_l}(x)$ is
$\iota(R(y_{+l}))$, so here no reversed window map is needed.

(c) Let $y\in\mathsf W^u$ with the sequence $y_{-l}\to y_0$ (Lemma~\ref{lem:pv-disc}(b); at the
centre $y_*=y_0$). Put $t^-_0=0$, $t^-_{l+1}=t^-_l+T(y_{-l-1})$, so $t^-_l\to\infty$ and
$\phi^{-t^-_l}(\iota(y))=\iota(y_{-l})$. For $t\in[t^-_l,t^-_{l+1}]$ the point
$\phi^{-t}(\iota(y))$
lies on the arc of $R$ from $\iota(y_{-l-1})$, hence in $\Reg$ by
Lemma~\ref{lem:pv-window}(a). The map $(\sigma,y')\mapsto\phi^\sigma(\iota(y'))$ is uniformly
continuous on $[0,T_2]\times\mathsf B_r$, and the arc of $y_0$ is contained in $\gamma$; so the
distance of these arcs to $\gamma$ tends to $0$, and $\iota(y)\in W^u_\Reg(\gamma)$. The
statement for $\mathsf W^s$ is proved in the same way.

(d) Fix data of Lemma~\ref{lem:ch-data} for $\gamma$, with the neighbourhood $\mathcal
U_{\mathrm{ch}}$ of $\gamma$ of \ref{chD5}. By continuity and compactness there is
$\rho_*\in(0,r]$ such that for $y'\in\mathsf B_r$ with $|y'-y_0|\le\frac43\rho_*$ the arc
$\{\phi^\sigma(\iota(y')):0\le\sigma\le T(y')\}$ lies in $\mathcal U_{\mathrm{ch}}$; let
$\mathsf V_*=\{|y-y_0|<\rho_*\}$. A point of\/ $\mathsf W^u\cap\mathsf V_*$ has the
coordinate $|u|<\rho_*\le r$, so the tangent space of\/ $\mathsf W^u$ at it is defined
\textup{(}Lemma~\ref{lem:pv-disc}(b)\textup{)}, and the same holds for $\mathsf W^s$. If\/
$y\in\mathsf W^u\cap\mathsf V_*$, its backward sequence
satisfies $|y_{-l}-y_0|\le\frac43|y-y_0|$ (Lemma~\ref{lem:pv-disc}(b), comparing with the
constant sequence $y_0$), and the backward orbit of\/ $\iota(y)$ is the union of the arcs from
the points $\iota(y_{-l-1})$; so it lies in $\mathcal U_{\mathrm{ch}}$. Now let
$y\in\mathsf W^u\cap\mathsf V_*$ and $x=\iota(y)$; by (c), $x\in W^u_\Reg(\gamma)$. Let
$\mathcal V\ni x$ and $W^u_x\subset\mathcal V$ be given by Lemma~\ref{lem:ch-local}(b) for
$W^u_\Reg(\gamma)$. For $y'\in\mathsf W^u\cap\mathsf V_*$ close to $y$ the point $\iota(y')$
lies in $\mathcal V$ and its whole backward orbit lies in $\mathcal U_{\mathrm{ch}}$, so
$\iota(y')\in W^u_x$ by property (iii) of Lemma~\ref{lem:ch-local}(b). Thus $\iota$ maps a
neighbourhood of $y$ in the $C^1$ manifold $\mathsf W^u$ into the embedded $C^1$ submanifold
$W^u_x$, and $D\iota(y)T_y\mathsf W^u\subset T_xW^u_x$. Also $X_{\hat F_0}(x)\in T_xW^u_x$
by (i), and $X_{\hat F_0}(x)\notin D\iota(y)(\R^{2n-2})$. So $\R X_{\hat F_0}(x)\oplus
D\iota(y)T_y\mathsf W^u$, of dimension $n$, is contained in $T_xW^u_x=E^u_x$, which has
dimension $n$ by (iv); the two spaces coincide. The stable case is the same.
\end{proof}

\subsection{Non-transverse heteroclinic points}\label{ss:pv-P3}
For $x\in W^u_\Reg(\gamma_1)$ and $s\in\R$ such that $\phi^s(x)$ is defined and the arc of the
orbit between $x$ and $\phi^s(x)$ lies in $\Reg$ \textup{(}for $s\le0$ this holds by the
definition of $W^u_\Reg(\gamma_1)$\textup{)}, the point $\phi^s(x)$ lies in
$W^u_\Reg(\gamma_1)$, and we have $D\phi^s(x)E^u_x=E^u_{\phi^s(x)}$: indeed
$\sup_{t\le0}|D\phi^t(\phi^s x)D\phi^s(x)v|=\sup_{t\le0}|D\phi^{t+s}(x)v|$ is finite for
$v\in E^u_x$, because $D\phi^{t'}(x)$ is bounded for $t'$ between $0$ and $s$, and both spaces
have dimension $n$ by Lemma~\ref{lem:ch-local}(b). The same holds for $E^s$, for points of
$W^s_\Reg(\gamma_2)$ and arcs in $\Reg$. In particular a point of
$W^u_\Reg(\gamma_1)\cap W^s_\Reg(\gamma_2)$, whose whole orbit lies in $\Reg$, is a link if and
only if every point of its orbit is a link.

\begin{lemma}[non-transversality in a section]\label{lem:pv-trace}
Let $\gamma_1$, $\gamma_2$ be hyperbolic cycles of\/ $\Reg_{\hat F_0,E_0}$, equal or not, with
data $(\Sigma_i,y_{i,0},T_{i,1},T_{i,2})$ as in Lemma~\textup{\ref{lem:pv-cycle}}, window maps
$R_i$, boxes $\mathsf B_i=\mathsf B_{r_i}$ and local manifolds $\mathsf W^u_1$, $\mathsf W^s_2$
of $(\hat F_0,E_0)$, and neighbourhoods $\mathsf V_{1*}$, $\mathsf V_{2*}$ as in
Lemma~\textup{\ref{lem:pv-tail}(d)}. Let $q_1\in\mathsf W^u_1\cap\mathsf V_{1*}$,
$q_2\in\mathsf W^s_2\cap\mathsf V_{2*}$, and let $\Phi$ be a window map from $\Sigma_1$ to
$\Sigma_2$ as in Lemma~\textup{\ref{lem:pv-window}}, with centre $q_1$, centre time $S>0$ and
$\Phi_{\hat F_0,E_0}(q_1)=q_2$. Then $x=\iota_2(q_2)\in W^u_\Reg(\gamma_1)\cap
W^s_\Reg(\gamma_2)$, and $x$ is a link if and only if
\[
 D\Phi_{\hat F_0,E_0}(q_1)\,T_{q_1}\mathsf W^u_1\cap T_{q_2}\mathsf W^s_2=\{0\} .
\]
\end{lemma}

\begin{proof}
By Lemma~\ref{lem:pv-tail}(c), $\iota_1(q_1)\in W^u_\Reg(\gamma_1)$ and $x\in
W^s_\Reg(\gamma_2)$; the arc from $\iota_1(q_1)$ to $x$ lies in $\Reg$ by \ref{pv-W1}, so
$x\in W^u_\Reg(\gamma_1)$. Write $X=X_{\hat F_0}$. By Lemma~\ref{lem:pv-tail}(d),
$E^s_x=\R X(x)\oplus D\iota_2T_{q_2}\mathsf W^s_2$ and $E^u_{\iota_1(q_1)}=\R X\oplus
D\iota_1T_{q_1}\mathsf W^u_1$. Differentiating $\iota_2(\Phi(y))=\phi^{T(y)}(\iota_1(y))$ we
get $D\iota_2D\Phi\,w=D\phi^SD\iota_1w+(DT\,w)X(x)$. Hence, by the invariance of $E^u$,
$E^u_x=D\phi^S E^u_{\iota_1(q_1)}=\R X(x)\oplus D\iota_2D\Phi(q_1)T_{q_1}\mathsf W^u_1$. Since
$T_x\Lambda=\R X(x)\oplus D\iota_2(\R^{2n-2})$ (Lemma~\ref{lem:pv-section}(a)), we obtain
$E^u_x\cap E^s_x=\R X(x)\oplus D\iota_2\bigl(D\Phi(q_1)T_{q_1}\mathsf W^u_1\cap
T_{q_2}\mathsf W^s_2\bigr)$. By Lemma~\ref{lem:ch-local}(c), $x$ is a link if and only if
$E^u_x\cap E^s_x=\R X(x)$.
\end{proof}

\begin{definition}[P3 data]\label{def:pv-P3}
A \emph{P3 datum} at $(\hat F_0,E_0)$ consists of:
\begin{enumerate}[label=\textup{(\roman*)},leftmargin=*]
\item hyperbolic cycles $\gamma_1$, $\gamma_2$ of\/ $\Reg_{\hat F_0,E_0}$, equal or not, and a
point $q_0\in W^u_\Reg(\gamma_1)\cap W^s_\Reg(\gamma_2)$ which does not lie on a cycle;
\item data $(\Sigma_i,y_{i,0},T_{i,1},T_{i,2})$ for $\gamma_i$ as in
Lemma~\ref{lem:pv-cycle}, with window maps $R_i$ (from $\Sigma_i$ to $\Sigma_i$), numbers
$r_i\le r_{i,0}$ of Lemma~\ref{lem:pv-disc} for $R_i$ with $\mathsf B_i=\mathsf B_{r_i}\subset
V_i$, such that $q_0$ does not lie in the tube $\mathcal K_i$ of\/ $R_i$ over $\mathsf B_i$,
$i=1,2$;
\item points $q_1\in\mathsf W^u_1\cap\Int\mathsf B_1$ and $q_2\in\mathsf W^s_2\cap\Int\mathsf
B_2$ of the local manifolds of $(\hat F_0,E_0)$, and a number $S>0$ with
$\phi^S_{\hat F_0}(\iota_1(q_1))=\iota_2(q_2)$ and $q_0=\phi^{s_q}_{\hat F_0}(\iota_1(q_1))$ for
some $s_q\in(0,S)$;
\item a window $[S_1,S_2]\ni S$ such that the assumptions of Lemma~\ref{lem:pv-window} hold for
$\Sigma_1$, $\Sigma_2$, $q_1$, $S_1<S<S_2$; $\Phi$ is the corresponding window map;
\item a line $\R v_0$, $v_0\ne0$, contained in $D\Phi_{\hat F_0,E_0}(q_1)T_{q_1}\mathsf
W^u_1\cap T_{q_2}\mathsf W^s_2$.
\end{enumerate}
\end{definition}

The orbit of $q_0$ is not periodic: a periodic orbit in $W^u_\Reg(\gamma_1)$ has distance $0$
to $\gamma_1$ at each of its points, so it would be $\gamma_1$. Hence $s\mapsto\phi^s_{\hat
F_0}(\iota_1(q_1))$ is injective on $\R$. By Lemma~\ref{lem:pv-trace}, if $q_i\in\mathsf
V_{i*}$, a line as in (v) exists if and only if $q_0$ is not a link \textup{(}Figure~\ref{fig:p3}\textup{)}.

\input{figures/fig-p3}

For a P3 datum we use the coordinates $y=y_{1,0}+s+u$ in $\mathsf B_1$ and
$y=y_{2,0}+s+u$ in $\mathsf B_2$ of Lemma~\ref{lem:pv-disc} (with the subspaces $\mathsf
E^s_i$, $\mathsf E^u_i$), and write $g_1=g_{1,\hat F,E}$, $h_2=h_{2,\hat F,E}$ for the graph
maps of $\mathsf W^u_{1,\hat F,E}$ and $\mathsf W^s_{2,\hat F,E}$. Let
$q_1=y_{1,0}+g_1(u_0)+u_0$ and $q_2=y_{2,0}+s_0'+h_2(s_0')$ at the centre. By (v) there are
$\xi_0\in\mathsf E^u_1$, $\eta_0\in\mathsf E^s_2$ with
\[
 v_0=D\Phi(q_1)\bigl(Dg_1(u_0)\xi_0+\xi_0\bigr)=\eta_0+Dh_2(s'_0)\eta_0 ,
\]
both nonzero. Fix hyperplanes $H_1\subset\mathsf E^u_1$, $H_2\subset\mathsf E^s_2$ complementary
to $\R\xi_0$, $\R\eta_0$, and a linear form $\ell$ on $\R^{2n-2}$ with $\ell(v_0)=1$. For
$(\hat F,E)$ near the centre and the unknown
$\mathsf x=(u,\kappa_1,s,\kappa_2)\in\mathsf E^u_1\times H_1\times\mathsf E^s_2\times
H_2\cong\R^{4n-6}$ put $q_1(u)=y_{1,0}+g_1(u)+u$, $q_2(s)=y_{2,0}+s+h_2(s)$,
\[
 V_1=D\Phi_{\hat F,E}(q_1(u))\bigl(Dg_1(u)(\xi_0+\kappa_1)+\xi_0+\kappa_1\bigr),\qquad
 V_2=\eta_0+\kappa_2+Dh_2(s)(\eta_0+\kappa_2),
\]
and
\begin{equation}\label{eq:pv-Q3}
 \hat Q(\hat F,\mathsf x,E)=\Bigl(\Phi_{\hat F,E}(q_1(u))-q_2(s),\ \frac{V_1}{\ell(V_1)}-
 \frac{V_2}{\ell(V_2)}\Bigr)\in\R^{2n-2}\times\ker\ell\cong\R^{4n-5} .
\end{equation}
The first component expresses that the transported point of the unstable manifold is the point
of the stable manifold, the second one that the transported line $\R(Dg_1(u)\xi+\xi)$,
$\xi=\xi_0+\kappa_1$, of its tangent space is the line $\R(\eta+Dh_2(s)\eta)$,
$\eta=\eta_0+\kappa_2$, of the tangent space of the stable manifold, written in the projective
chart $[V]\mapsto V/\ell(V)$ of the lines not contained in $\ker\ell$. The lines in
$T\mathsf W^u_1$ close to $\R(Dg_1(u_0)\xi_0+\xi_0)$ are exactly those of the form
$\R(Dg_1(u)\xi+\xi)$ with $\xi=\xi_0+\kappa_1$, $\kappa_1\in H_1$ small, and similarly for
$\mathsf W^s_2$; so there are $2(n-1)+2(n-2)=4(n-1)-2$ unknowns and $(2n-2)+(2n-3)$ equations.

\begin{proposition}[chart for a non-transverse heteroclinic point]\label{prop:pv-P3}
For a P3 datum there are a neighbourhood $\hat U\times B\times J$ of\/ $(\hat F_0,\mathsf
x_0,E_0)$, $\mathsf x_0=(u_0,0,s'_0,0)$, and probes such that \eqref{eq:pv-Q3} defines a route
chart of order $4(n-1)-2$ with $\hat Q(\hat F_0,\mathsf x_0,E_0)=0$, and neighbourhoods $\mathsf
V$ of $q_1$ in $\R^{2n-2}$ and $\mathsf L$ of\/ $[v_0]$ in the projective space of\/
$\R^{2n-2}$ with the following \emph{detection property}. Let $(\hat F,E)\in\hat U\times J$,
let $q'_1\in\mathsf B_1\cap\mathsf V$ be a point having a sequence of backward $R_{1,\hat
F,E}$-iterates in $\mathsf B_1$ \textup{(}as in Lemma~\textup{\ref{lem:pv-disc}(b))}, such that
$q'_2=\Phi_{\hat F,E}(q'_1)\in\mathsf B_2$ and all forward $R_{2,\hat F,E}$-iterates of $q'_2$
are defined and lie in $\mathsf B_2$, and let $v\ne0$ with $[v]\in\mathsf L$ and
\[
 v\in D\Phi_{\hat F,E}(q'_1)\,T_{q'_1}\mathsf W^u_{1,\hat F,E}\cap T_{q'_2}\mathsf
 W^s_{2,\hat F,E} .
\]
Then $\hat Q(\hat F,\mathsf x,E)=0$ for some $\mathsf x\in B$.
\end{proposition}

\begin{proof}
\emph{Domain and regularity.} Let $\hat U\times J$ be contained in the neighbourhoods
$\hat U_{r_i}\times J_{r_i}$ of Lemma~\ref{lem:pv-disc} and in that of
Lemma~\ref{lem:pv-window} for $\Phi$, with the neighbourhood $V_\Phi$ of $q_1$. For $\mathsf x$
near $\mathsf x_0$ and $(\hat F,E)\in\hat U\times J$ the point $q_1(u)$ lies in $V_\Phi$
(continuity of $g_1$) and $\ell(V_1)$, $\ell(V_2)$ are close to $1$. The maps $g_1$, $D_ug_1$,
$h_2$, $D_sh_2$ are regular by Lemma~\ref{lem:pv-disc}, and $\Phi$, $D_y\Phi$ are regular by
Lemma~\ref{lem:pv-window}(b); so $\hat Q$ is regular. At the centre $V_1=V_2=v_0$ and
$\Phi(q_1)=q_2$, so $\hat Q(\hat F_0,\mathsf x_0,E_0)=0$.

\emph{Locality.} If\/ $\hat F=\hat F'$ on $\T^n\times\mathcal U^\varrho$, then by
Lemma~\ref{lem:pv-window}(d) we have $R_{i,\hat F,E}=R_{i,\hat F',E}$ on $\mathsf B_i$ and
$\Phi_{\hat F,E}=\Phi_{\hat F',E}$. The local manifolds are defined by $R_i$ on $\mathsf B_i$
only, so $g_1$, $h_2$ and their derivatives coincide, and $\hat Q(\hat F,\cdot,E)=\hat Q(\hat
F',\cdot,E)$.

\emph{Rank at the centre.} Apply Lemma~\ref{lem:pv-box} to $\Phi$ with the centre $q_1$, the
time $S$, the injective arc $s\mapsto\phi^s_{\hat F_0}(\iota_1(q_1))$, $s_b=s_q$, $w_b=q_0$,
and $\mathcal K=\mathcal K_1\cup\mathcal K_2$, a compact set not containing $q_0$. For each
probe curve $\hat F^{\mathsf q}_u$ of that lemma, $\hat F^{\mathsf q}_u=\hat F_0$ on the open
set $(\T^n\times D)\setminus Z$, $Z$ compact in $\mathcal N$, which contains $\mathcal K$; the
arcs of $R_i$ from the points of\/ $\mathsf B_i$ for $(\hat F_0,E_0)$ lie in $\mathcal K_i$, so
by Lemma~\ref{lem:pv-window}(d) $R_{i,\hat F^{\mathsf q}_u,E_0}=R_{i,\hat F_0,E_0}$ on
$\mathsf B_i$ for small $|u|$. Hence $g_1$, $h_2$ and $V_2$ do not depend on $u$ at $E_0$, and
\[
 \partial_u\hat Q(\hat F^{\mathsf q}_u,\mathsf x_0,E_0)|_{u=0}=\Bigl(\partial_u\Phi_u(q_1),\
 \Pi_\ell\bigl(\partial_uD\Phi_u(q_1)\,w_0\bigr)\Bigr),\qquad w_0=Dg_1(u_0)\xi_0+\xi_0,
\]
where $\Phi_u=\Phi_{\hat F^{\mathsf q}_u,E_0}$ and $\Pi_\ell(V)=V-\ell(V)v_0$ is the
derivative of
$V\mapsto V/\ell(V)$ at $v_0$, the projection onto $\ker\ell$ along $v_0$. By
Lemma~\ref{lem:pv-box}(a) there are $2n-2$ polynomials of degree one for which the first
components form a basis of\/ $\R^{2n-2}$. Let $\mathfrak a\in\mathfrak{sp}$; by
Lemma~\ref{lem:pv-box}(b) there is a quadratic polynomial for which the first component
vanishes and the second one is $\Pi_\ell(\mathfrak aD\Phi(q_1)w_0)=\Pi_\ell(\mathfrak av_0)$.
For every $w\in\R^{2n-2}$ there is a symmetric matrix $S$ with $Sv_0=-Jw$, for instance
$S=(\bar w v_0^t+v_0\bar w^t)/|v_0|^2-(\bar w\cdot v_0)v_0v_0^t/|v_0|^4$ with $\bar w=-Jw$ and
the Euclidean product; then $\mathfrak a=JS\in\mathfrak{sp}$ satisfies $\mathfrak av_0=w$. So
the vectors $\Pi_\ell(\mathfrak av_0)$ fill $\ker\ell$, and $2n-3$ quadratic probes suffice. The
matrix of the variations of these $4n-5$ probes is block triangular with surjective diagonal
blocks, so (R2) holds at the centre, and on a smaller neighbourhood $\hat U\times B\times J$ as
in the proof of Proposition~\ref{prop:pv-P1}.

\emph{Detection.} We first fix $B$ as above, a product of small balls around $u_0$, $0$,
$s'_0$, $0$, and then shrink $\hat U\times J$ and choose $\mathsf V$, $\mathsf L$. Let
$q'_1$, $v$ be as in the statement. By Lemma~\ref{lem:pv-disc}(b),(c),
$q'_1=y_{1,0}+g_1(u')+u'$ and $q'_2=y_{2,0}+s'+h_2(s')$ with $|u'|\le r_1$, $|s'|\le r_2$. If
$q'_1\in\mathsf V$ is close to $q_1$, then $u'$ is close to $u_0$, and $s'$, the
$\mathsf E^s_2$-component of $\Phi_{\hat F,E}(q_1(u'))-y_{2,0}$, is close to $s'_0$ by
continuity of\/ $\Phi$ and $g_1$. Normalize $\ell(v)=1$, possible for $[v]\in\mathsf L$ close
to $[v_0]$. Since $D\Phi(q'_1)^{-1}v\in T_{q'_1}\mathsf W^u_1$ is of the form $Dg_1(u')\xi+\xi$,
we have $\xi=\pi^u_1D\Phi_{\hat F,E}(q'_1)^{-1}v$, where $\pi^u_1$ is the projection onto
$\mathsf E^u_1$ along $\mathsf E^s_1$; and $v=\eta+Dh_2(s')\eta$ with $\eta=\pi^s_2v$. These
expressions depend continuously on $(\hat F,E,u',v)$ and equal $\xi_0$, $\eta_0$ at the
centre. Hence, for suitable $\mathsf V$, $\mathsf L$ and $\hat U\times J$, we can write
$\xi=a_1(\xi_0+\kappa_1)$, $\eta=a_2(\eta_0+\kappa_2)$ with $a_i$ close to $1$ and
$\kappa_i\in H_i$ small, and $\mathsf x=(u',\kappa_1,s',\kappa_2)\in B$. For this $\mathsf x$,
$\Phi(q_1(u'))=q'_2=q_2(s')$, $V_1=v/a_1$, $V_2=v/a_2$, so $V_1/\ell(V_1)=v=V_2/\ell(V_2)$ and
$\hat Q(\hat F,\mathsf x,E)=0$.
\end{proof}

\begin{remark}[detection and the tails]\label{rem:pv-cover}
The detection property of Proposition~\ref{prop:pv-P3} requires that the whole backward
sequence of crossings of $q'_1$ stays in $\mathsf B_1$ and the whole forward sequence of
$q'_2$ stays in $\mathsf B_2$; closeness of a non-transverse heteroclinic point of a nearby
system to $q_0$ is not enough. Indeed $W^u_\Reg(\gamma_1)$ may accumulate on itself, for
instance near a transverse homoclinic orbit of $\gamma_1$: a point $q'$ close to $q_0$ may lie
on $W^u_\Reg(\gamma_{1,\hat F,E})$ because its backward orbit follows $\gamma_1$ for a while,
makes an excursion along a homoclinic loop and only then converges to the cycle. The crossing
of such a point near $q_1$ lies on a sheet of the unstable manifold which is $C^1$-close to
$\mathsf W^u_1$ but is not $\mathsf W^u_1$, and a common tangent line there is not a zero of
the chart. In a covering argument a non-transverse heteroclinic point must therefore be
recorded together with its sequences of crossings, in the uniform metric on convergent
sequences: if the sequences of a nearby configuration are uniformly close to those of the
centre and the latter have a margin inside the boxes, then all crossings lie in the boxes,
and Proposition~\ref{prop:pv-P3} applies.
\end{remark}

\subsection{Reduction}\label{ss:pv-reduction}
A \emph{P1, P2, P3 configuration} at $(F,E)$, where $F\in\Sect(O,\bar a)$ and $E\in\cI$, is a
P1, P2, P3 datum (Definitions~\ref{def:pv-P1}, \ref{def:pv-P2}, \ref{def:pv-P3}) at
$(\mathsf eF,E)$ in place of $(\hat F_0,E_0)$.

\begin{lemma}\label{lem:pv-reduction}
Let $F\in\Sect(O,\bar a)$ and $E\in\cI$. If there is no P1, P2 or P3 configuration at
$(F,E)$, for any choice of sections, windows and boxes, then $\Reg^\varrho_{F,E}$ satisfies
\ref{Pe1}--\ref{Pe3}.
\end{lemma}

\begin{proof}
We apply the preceding results with $(\mathsf eF,E)$ as the centre; recall
$\Reg_{\mathsf eF,E}=\Reg^\varrho_{F,E}$.

\ref{Pe1}: Let $\gamma$ be a cycle of\/ $\Reg$ with a multiplier $\zeta$ which is a root of
unity, of minimal period $\tau$, and $w_0\in\gamma$. By Lemma~\ref{lem:pv-section}(c) there is
a clock section $\Sigma$ with $w_0=\iota(y_0)$ and $\gamma\cap\overline\Sigma=\{w_0\}$, and
with $\eps_0$ of Lemma~\ref{lem:pv-cycle} and $T_1=\eps_0$, $T_2=3\tau/2$ we get a P1
configuration.

\ref{Pe2}: Let $\gamma\ne\gamma'$ be cycles and $k,k'$ positive integers with
$k\mathcal A(\gamma)=k'\mathcal A(\gamma')$. If one of them has the multiplier $1$, which is a
root of unity, there is a P1 configuration by the preceding paragraph. Otherwise the data of
Lemma~\ref{lem:pv-cycle} for both cycles give a P2 configuration.

\ref{Pe3}: Let $\gamma_1$, $\gamma_2$ be hyperbolic cycles of\/ $\Reg$ and $x\in
W^u_\Reg(\gamma_1)\cap W^s_\Reg(\gamma_2)$. \emph{Case 1: $x$ lies on a cycle $\gamma$.} As
remarked after Definition~\ref{def:pv-P3}, $\gamma=\gamma_1$, and in the same way
$\gamma=\gamma_2$. Take data $(\Sigma,y_0,T_1,T_2)$ for $\gamma$ with $\iota(y_0)=x$
(Lemma~\ref{lem:pv-section}(c)). By Lemma~\ref{lem:pv-tail}(d) at $y=y_0\in\mathsf
W^u\cap\mathsf W^s$, $E^u_x\cap E^s_x=\R X(x)\oplus D\iota(T_{y_0}\mathsf W^u\cap
T_{y_0}\mathsf W^s)$ (as in the proof of Lemma~\ref{lem:pv-trace}). The tangent spaces are the
graphs of linear maps $\mathsf E^u\to\mathsf E^s$ and $\mathsf E^s\to\mathsf E^u$ of norms
$\le\frac13$ (Lemma~\ref{lem:pv-disc}(b),(c)); a common vector $\xi'+\xi$, $\xi'=Dg\,\xi$,
$\xi=Dh\,\xi'$, satisfies $|\xi|\le\frac19|\xi|$, so it is $0$. By
Lemma~\ref{lem:ch-local}(c), $x$ is a link.

\emph{Case 2: $x$ does not lie on a cycle.} Take data $(\Sigma_i,y_{i,0},T_{i,1},T_{i,2})$
for $\gamma_i$ (Lemma~\ref{lem:pv-cycle}). As $r\to0$ the tubes of $R_i$ over $\mathsf B_r$
converge to $\gamma_i$ (uniform continuity of $(\sigma,y)\mapsto\phi^\sigma(\iota_i(y))$, and
the arc of $y_{i,0}$ lies on $\gamma_i$), and $x\notin\gamma_i$; choose $r_i$ so small that
$x\notin\mathcal K_i$. By Lemma~\ref{lem:pv-tail}(a),(b), with $\mathsf V=\mathsf
V_{i*}\cap\Int\mathsf B_i$ and $T_*=1$, there are $t_1,t_2\ge1$ with
$\phi^{-t_1}(x)=\iota_1(q_1)$, $q_1\in\mathsf W^u_1\cap\mathsf V_{1*}\cap\Int\mathsf B_1$, and
$\phi^{t_2}(x)=\iota_2(q_2)$, $q_2\in\mathsf W^s_2\cap\mathsf V_{2*}\cap\Int\mathsf B_2$; in
particular every point of $W^u_\Reg(\gamma_1)\cap W^s_\Reg(\gamma_2)$ off the cycles has
backward and forward crossings in the boxes with all further crossings in the boxes. Let
$S=t_1+t_2$, $s_q=t_1$. The whole orbit of $x$ lies in $\Reg$. The crossing times of the
orbit of $\iota_1(q_1)$ with $\overline\Sigma_2$ are isolated, by the transversality of
Lemma~\ref{lem:pv-section}(a); so there is a window $[S_1,S_2]\ni S$, $0<S_1<S<S_2$, in which
$S$ is the only one, and Lemma~\ref{lem:pv-window} gives the window map $\Phi$ with
$\Phi(q_1)=q_2$. If $x$ were not a link, Lemma~\ref{lem:pv-trace} would give a line as in
Definition~\ref{def:pv-P3}(v), and we would have a P3 configuration. Hence $x$ is a link.
\end{proof}

In particular \ref{Pe2} needs no separate treatment for cycles with the multiplier $1$, and
\ref{Pe3} needs no chart at points of the cycles themselves.
}{}
\IfFileExists{sections/52-sides.tex}{\section{Sides and labels: the singularities of the projections}\label{sec:sides}

The exclusions \ref{M1}--\ref{M5} concern the two sides of a passage and their labels. In
this section the sides are continued, together with their labels, to all pairs
$(\hat F,E)$ near a centre by means of the frozen twist charts of
Proposition~\ref{prop:pb-twist}; we show that a probe placed on the arc of one side just
before the section moves this side together with its label, and we construct route charts
for four types of configurations: a common line of the two kernels (type M1), a degenerate
zero of the density of the meeting surface (type J), a degenerate loss of immersivity of a
label along the singular curve (types I$_\pm$), and two singular positions whose labels and
singular directions are related by an iterate of the step (types T$_\pm$; Figure~\ref{fig:configurations}).
Lemma~\ref{lem:sl-reduction} shows that a passage without such configurations satisfies
\ref{M1}--\ref{M5}. The last subsection treats arrows.

\subsection{Setting and conventions}\label{ss:sl-setting}

Throughout the section a centre $(F_0,E_0)$, with $F_0$ in the sector, and a route $\varrho$
are fixed. We use the spaces $X$, $Y$, the extension operator $\mathsf e$, regular maps
(Definition~\ref{def:rc-regular}) and their calculus (Lemmas~\ref{lem:rc-regular}
and~\ref{lem:rc-calculus}, Corollary~\ref{lem:rc-curve}). A map of $(\hat F,E)$ and of finitely many
further variables is \emph{regular with $k$ space derivatives} if it and its derivatives of
orders at most $k$ with respect to the further variables are regular.

\smallskip\noindent\textbf{The twist chart.} Let $\mathfrak T_0$ be a twist chart of
$\Reg^\varrho_{F_0,E_0}$, with the reduced chart $(\mathbb V,\vartheta,d,\Xi_0)$ and the
Hamiltonian $\mathcal K_0$, or a twist chart on a restricted chart
(Section~\ref{ss:ring-restricted}); in the second case $(\mathbb V,\vartheta,d,\Xi_0)$
denotes the restricted chart $(\mathbb W',\hat J\cdot d\hat Y,d,\Xi_1\circ\imath_1)$ and
$\mathcal K_0=\widehat{\mathcal H}_1$. The twist chart is then given in the coordinates of the
second frame\/ $\Theta$ of Proposition~\ref{prop:pb-nested}, with the time $s'$, the step $d_2$
and the form $\vartheta_2$; in the applications $s=\kappa_2s'$ and $\kappa_2d_2=d$
\textup{(}Remark~\ref{rem:pb-times}(3), (4)\textup{)}, so that its step is the map of the
time $d$ of the restricted chart. We transport its objects by\/ $\Theta$ to the restricted
chart and use the time $s$; the requirements \ref{T1r}--\ref{T4r} hold in the coordinates of\/
$\Theta$. On slices $\Theta^*(d\hat J\wedge d\hat Y)=c_2\,d\vartheta_2$ with the constant
$c_2\ne0$ of\/ $\Theta$. We put $\sigma_*=\sigma$ for a twist chart of\/ $\Reg$ and for a
fold chart, and $\sigma_*=\sigma/c_2$ for a twist chart on a restricted chart, where $\sigma$
is the sign of the twist chart; $\sigma_*$ is the constant in the identities for the forms
below \textup{(}Lemma~\ref{lem:sl-sides}(b)\textup{)}, and only $\sigma_*\ne0$ is used. We write $\dim\mathbb V=2q$: $q$ is the number $m$ of
Sections~\ref{sec:ring} and~\ref{sec:passage} for a chart of $\Reg$, and the number $q$ of
Section~\ref{ss:ring-restricted} for a restricted chart. The fibres have dimension $q-1$. We
use the conventions (i)--(iv) of Section~\ref{ss:ps-setting}: the lifted space
$\widehat{\mathcal V}$, the shift $T_d$, the field $\mathcal X=\partial_s+X_{\mathcal K}$,
its flow $\Phi^t$, the form $\mathcal A=\vartheta-\mathcal K\,ds$, the restricted flow
$\varphi_{t_1,t_0}$, and linear coordinates $v\in\R^{2q}$ on $\mathbb V$. Polynomials,
Taylor polynomials and orders of vanishing on $\mathbb V$ refer to these coordinates; in
them $d\vartheta$ has coefficients of class $C^4$ \textup{(}in the charts of
Propositions~\ref{prop:ring-normal}, \ref{prop:ring-family} and of the restricted charts
and of the fold charts they are constant, $\vartheta$ being $J\,dY+P\cdot dx$, $\hat J\cdot
d\hat Y$, respectively $j\,dY+P\cdot dx$\textup{)}. A
function or map \emph{vanishes to the order $i$} at a point if it and its derivatives of
orders at most $i$ vanish there.

\smallskip\noindent\textbf{Slices.} For $s\in\R$ the \emph{slice} $\widehat{\mathcal V}_s$
is the set of the points of $\widehat{\mathcal V}$ with the time $s$; it is identified with
an open subset of $\mathbb V$. Since $ds$ vanishes on slices, the restriction of
$d\mathcal A$ to every slice is
\[
 \Omega=d\vartheta ,
\]
whatever the Hamiltonian is. For $s_1,s_2\in\R$ let $\mathcal P_{s_2,s_1}$ be the
restriction of $\Phi^{s_2-s_1}$ to $\widehat{\mathcal V}_{s_1}$, the \emph{transition map}
from the slice $s_1$ to the slice $s_2$, defined on an open set. Since
$(\Phi^t)^*d\mathcal A=d\mathcal A$, it is symplectic: $\mathcal P_{s_2,s_1}^*\Omega=\Omega$.

\smallskip\noindent\textbf{Hamiltonian fields.} For a function $h$ of class $C^1$ on an
open subset of a slice, $X_h$ is defined by $\iota_{X_h}\Omega=-dh$. With this convention
the field of the system of the chart is $\partial_s+X_{\mathcal K(\cdot,s)}$: indeed
$\iota_{\partial_s+X_{\mathcal K}}(d\vartheta-d\mathcal K\wedge ds)=\iota_{X_{\mathcal K}}
d\vartheta+d_v\mathcal K-d_v\mathcal K(X_{\mathcal K})\,ds=0$. On the annulus
$\R\times\mathsf P$ of the lifted labels, with $\omega=dp\wedge da$, the field
$X^\omega_h$ is defined by $\iota_{X^\omega_h}\omega=-dh$. This is the convention of
Section~\ref{sec:probes}. A symplectic map $\mathcal P$ transports Hamiltonian fields:
$D\mathcal P\,X_h=X_{h\circ\mathcal P^{-1}}\circ\mathcal P$.

\smallskip\noindent\textbf{What is used from Section~\ref{sec:probes}.} Let
$\mathcal R\subset\widetilde{\mathcal V}$ be the reading region of $\mathfrak T_0$
(Definition~\ref{def:pb-reading}); for a twist chart on a restricted chart\/ $\mathcal R$
is the image\/ $\Theta(\mathsf R_2)$ of the reading region of the second datum of
Proposition~\ref{prop:pb-nested}, a subset of the domain of the restricted chart, as in
Section~\ref{ss:vi-sections}. Let $\overline{\mathcal R}$ be its closure; its image
$\Xi_0(\overline{\mathcal R})$ is compact.
\begin{enumerate}[label=\textup{(F\arabic*)},leftmargin=*]
\item\label{sl-F1} \emph{Frozen charts} (Propositions~\ref{prop:pb-twist},
\ref{prop:pb-nested}). On a neighbourhood $\hat U\times J$ of $(\mathsf eF_0,E_0)$ there are
the frozen Hamiltonian $\mathcal K_{\hat F,E}$ (Lemma~\ref{lem:pb-frame}(b)) and frozen
objects $\imath$, $\mathsf W^s$, $\mathsf W^u$, $\varphi$, $f$ which satisfy \ref{T1r},
\ref{T2r}, \ref{T4r} for the system of $\mathcal K_{\hat F,E}$ \textup{(}for a twist chart on
a restricted chart in the coordinates of\/ $\Theta$, as described above\textup{)}, with the
same $\mathsf P$, $\sigma$, $\mu_f$, $r_f$, with the constant $C_f$ of\/ $\mathfrak T_0$ in
the first part of \ref{T4r} \textup{(}the hypothesis $|\xi_0|<r_f/C_f$ and the bound for
$|\xi(s)|$\textup{)} and a constant $C_f'\ge C_f$, independent of $(\hat F,E)$, in the bounds
for the derivatives \textup{(}Proposition~\ref{prop:pb-twist}(a)\textup{)}, and which are
those of $\mathfrak T_0$ at the centre. We omit the index $(\hat F,E)$ when no confusion is
possible, and write the index $0$ for the centre.
\item\label{sl-F2} \emph{Regularity.} For fixed times the maps
$(x,\xi)\mapsto\mathsf W^{s}(t,x,\xi)$, $\mathsf W^{u}(t,x,\xi)$,
$x\mapsto\varphi_{t_1,t_0}(x)$,
$v\mapsto\mathcal P_{t_1,t_0}(v)$ and $x\mapsto f(x)$ are regular with four space
derivatives on their open domains. This is the regularity statement of
Proposition~\ref{prop:pb-twist}\,(b), which gives $r=6$ space derivatives; for a restricted
chart the system of the chart is that of\/ $\widehat{\mathcal H}_{1,\hat F,E}$, which is of
class $C^{r_1+2}$ along smooth families by Proposition~\ref{prop:pb-nested}\,(a), and the
regularity of its transition maps follows from Lemma~\ref{lem:rc-calculus} (flows).
\item\label{sl-F3} \emph{Locality.} The objects of \ref{sl-F1} depend on $(\hat F,E)$ only
through the restriction of $\mathcal K_{\hat F,E}$ to $\mathcal R$
\textup{(}Propositions~\ref{prop:pb-twist}\,(c), \ref{prop:pb-nested}\,(c)\textup{)}. For a
chart of\/ $\Reg$ the value $\mathcal K_{\hat F,E}(v,s)$ depends on $\hat F$ only through its
restriction to the segment of Lemma~\ref{lem:pb-level} over the point $\Psi(v,s)$ of the
frame at the energy $E$ \textup{(}Lemma~\ref{lem:pb-frame}(d)\textup{)}; these segments lie
in $\T^n\times\mathcal U^\varrho$, and the segments over a compact set of points $(v,s)$ and
of energies form a compact set. For a restricted chart this holds for the
Hamiltonian $\mathcal K_{1,\hat F,E}$ of the first chart, but not for
$\mathcal K_{\hat F,E}=\widehat{\mathcal H}_{1,\hat F,E}$, which is formed with the first
frozen graph; this function and all the objects of \ref{sl-F1} depend on $\hat F$ only
through its restriction to the union of the segments over the image of the reading region
of the first datum, a set whose closure is a compact subset of\/
$\T^n\times\mathcal U^\varrho$ \textup{(}Proposition~\ref{prop:pb-nested}\,(c)\textup{)}.
\item\label{sl-F4} \emph{Probes} (Corollary~\ref{cor:pb-chart-probe}), in the following form.
Let $v_1\in\widehat{\mathcal V}_{s_1}$ and $0<t_3<t_4$ be such that the points
$\Xi_0(\Phi_0^{-t}(v_1))$, $0\le t\le t_4$, do not lie in $\Xi_0(\overline{\mathcal R})$; let
$\mathcal N$ be a neighbourhood in $\T^n\times\mathcal U^\varrho$ of the physical arc
$\Xi_0(\{\Phi_0^{-t}(v_1):t_3\le t\le t_4\})$, let $s'<s_1-t_4$ be such that
$\Phi_0^{s'-s_1}(v_1)$ is defined and the map $t\mapsto\Xi_0(\Phi_0^{-t}(v_1))$,
$0\le t\le s_1-s'$, is injective, and let $h$ be a function of class $C^\infty$ on a
neighbourhood of $v_1$ in $\widehat{\mathcal V}_{s_1}$. Then there is a $C^\infty$ curve
$\epsilon\mapsto\hat F_\epsilon$ in $Y$, $|\epsilon|<\epsilon_0$, with
$\hat F_0=\mathsf eF_0$, whose tangent $\hat P_h$ at $\epsilon=0$ depends linearly on $h$ and
vanishes outside a compact subset of $\mathcal N$, such that
$\mathcal K_{\hat F_\epsilon,E_0}(v,s)=\mathcal K_0(v,s)$ for all $\epsilon$ and all
$(v,s)$ with $\Xi_0(v,s)\notin\mathcal N$, and such that the transition maps
$\mathcal P^\epsilon_{s_1,s'}$ of the system of $\mathcal K_{\hat F_\epsilon,E_0}$ satisfy
$\partial_\epsilon\mathcal P^\epsilon_{s_1,s'}|_{\epsilon=0}=X_h\circ\mathcal P^0_{s_1,s'}$
near $\Phi_0^{s'-s_1}(v_1)$.
\item\label{sl-F5} \emph{Probes on a first graph} (Lemma~\ref{lem:pb-normal}\,(d), (e)). For
a twist chart on a restricted chart, \ref{sl-F1}--\ref{sl-F3} hold for the second
construction, applied to the restricted Hamiltonian $\widehat{\mathcal H}_{1,\hat F,E}$ of the
frozen first chart, and \ref{sl-F4} holds in the following form. Let $v_1$, $t_3$, $t_4$,
$s'$, $h$ be as in \ref{sl-F4}, let\/ $\mathcal N_1$ be a neighbourhood, in the lifted domain
of the restricted chart, of a point $\Phi_0^{-t}(v_1)$ with $t_3<t<t_4$, on which the time
varies by less than $d$ and whose closure does not meet the lift of\/
$\overline{\mathcal R}$, and let\/ $\mathcal N$ be a neighbourhood in\/
$\T^n\times\mathcal U^\varrho$ of the physical image of the closure of\/ $\mathcal N_1$. Then
there are a $C^\infty$ curve $\epsilon\mapsto\hat F_\epsilon$ in $Y$ with
$\hat F_0=\mathsf eF_0$, whose tangent depends linearly on $h$ and vanishes outside a compact
subset of\/ $\mathcal N$, and a function\/ $\mathsf g$ of class $C^b$, of period $d$ in the
time, whose support lies in the union of the translates of a compact subset of\/
$\mathcal N_1$ by the multiples of $d$, depending linearly on $h$, such that along
the curve the first frozen graph and its canonization are those of the centre,
\[
 \mathcal K_{\hat F_\epsilon,E_0}=\widehat{\mathcal H}_{1,\hat F_\epsilon,E_0}
 =\widehat{\mathcal H}_{1,0}+\epsilon\,\mathsf g
\]
exactly, and the transition maps of this system satisfy
$\partial_\epsilon\mathcal P^\epsilon_{s_1,s'}|_{\epsilon=0}=X_h\circ\mathcal P^0_{s_1,s'}$
near $\Phi_0^{s'-s_1}(v_1)$. In particular $\mathcal K_{\hat F_\epsilon,E_0}=\mathcal K_0$
outside the translates of\/ $\mathcal N_1$, hence on\/ $\mathcal R$, and the frozen objects of the twist chart
are those of the centre \textup{(}Lemma~\ref{lem:pb-normal}\,(e2)\textup{)}.
\end{enumerate}
In \ref{sl-F4} the probe acts in a flow box around the arc between the slices $s_1-t_4$ and
$s_1-t_3$; we use only the properties listed. In \ref{sl-F4} and \ref{sl-F5} the function
$\hat F_\epsilon-\mathsf eF_0$ vanishes outside the union of the segments of
Lemma~\ref{lem:pb-realize} over the support of the function $\tilde b$ of the probe
\textup{(}$\tilde b=\mathsf b$ of Lemma~\ref{lem:pb-box}, respectively the function of
Lemma~\ref{lem:pb-normal}(d)\textup{)}; these segments have the length $4\eta'$ in the
momentum of the clock, where the length $\eta'$ of the probe is a free small parameter
\textup{(}Lemma~\ref{lem:pb-realize}\textup{)}, and $\eta'$ is taken so small, and the support
of $\tilde b$ so close to the arc, that this union is a compact subset of\/ $\mathcal N$.
Corollary~\ref{cor:pb-chart-probe} and Lemma~\ref{lem:pb-normal} are stated for functions of
class $C^b$, so they apply to the functions $h$ of class $C^\infty$ used below.

\smallskip\noindent\textbf{Standing properties of the passages.} The passages are those of
an admissible system and satisfy the requirements \ref{vi-V0}, \ref{vi-V1} of
Section~\ref{ss:vi-sections} \textup{(}they can be met by Lemma~\ref{lem:vi-sections}\textup{)},
which we use in the following physical form. Let $\mathcal S$ be the section of the passage and
$\tau_{\max}$ its number.
\begin{enumerate}[label=\textup{(V\arabic*)},leftmargin=*,start=0]
\item\label{sl-V0} $\Xi_0(w)\notin\Xi_0(\overline{\mathcal R})$ for every $w\in\mathcal S$.
\item\label{sl-V1} For every point $w$ of the traces the map $t\mapsto\Xi_0(\Phi_0^t(w))$,
$|t|\le\tau_{\max}$, is injective, and its image meets $\Xi_0(\mathcal S)$ only at
$\Xi_0(w)$; and $\Xi_0$ is injective on $\mathcal S$, that is, two points of the lifted
section with the same physical image differ by a translation of the time by a multiple
of $d$.
\end{enumerate}

\subsection{Frozen passage germs}\label{ss:sl-germs}

The sides of a passage are continued on the slice through a given point rather than on the
section. The slice carries the form $\Omega$, which does not depend on $(\hat F,E)$ and on
the probes, and it is of class $C^\infty$, while in Definition~\ref{def:ps-passage} the
section is only of class $C^1$ and the form $d\mathcal A|_{\mathcal S}$ depends on the
Hamiltonian. The two descriptions are related by the flow
(Lemma~\ref{lem:sl-sides}\,(d)).

\begin{definition}[frozen passage germs]\label{def:sl-germ}
A \emph{past germ} consists of the following data.
\begin{enumerate}[label=\textup{(\roman*)},leftmargin=*]
\item A twist chart $\mathfrak T_0$ of\/ $\Reg^\varrho_{F_0,E_0}$ with $q$ pairs, obtained from
Proposition~\ref{prop:ring-normal} or~\ref{prop:ring-family} with the margins of
Proposition~\ref{prop:pb-twist}, or a fold chart
\textup{(}Proposition~\ref{prop:pb-twist}\,(e)\textup{)}, or a twist chart on a restricted
chart obtained in the same way \textup{(}Proposition~\ref{prop:pb-nested}\textup{)}, and a
ring\/ $\fA_0$ of it.
\item A passage \textup{(}Definition~\ref{def:ps-passage}\textup{)} or a fold passage
\textup{(}Definition~\ref{def:fx-passage}\textup{)} of\/ $\mathfrak T_0$ and\/ $\fA_0$, with
the section $\mathcal S$, the numbers $H$ \textup{(}or $H_{\mathrm p}$\textup{)} and
$\tau_{\max}$ and the maps $(A^n_\pm,\lambda^n_\pm)$, satisfying \ref{sl-V0}, \ref{sl-V1},
whose compact set of Definition~\ref{def:ps-passage}\,(b), respectively
Definition~\ref{def:fx-passage}\,(b), in which the arcs of \ref{ps-b1} lie, is contained in
the margin set of the frame of \textup{(i)} \textup{(}for a twist chart on a restricted chart,
in the domain $\mathbb W'\times(\R/d\Z)$ of the restricted chart of
Proposition~\ref{prop:pb-nested}\textup{)}.
\item A point $w_0\in\hat{\mathcal W}^-$ with the time $s_0$, a representation
$w_0=\hat w^{n_0}_-(Q_0,p_0)$, and numbers $\tau_0\in(0,\tau_{\max}]$,
$x_0\in\R\times\mathsf P$ \textup{(}lifted angle\textup{)} and $\xi_0$ with
$|\xi_0|<r_f/C_f$ as in \ref{ps-b1} for $(Q_0,p_0)$ and $n_0$; we put $t_0=s_0-\tau_0$, and
the lift $x_0$ is chosen so that $\varphi_{n_0d,t_0}(x_0)=(A^{n_0}_-(Q_0,p_0),p_0)$ in
$\R\times\mathsf P$.
\item A neighbourhood $\hat U\times J$ of $(\mathsf eF_0,E_0)$ as in \ref{sl-F1} and an open
ball $B^-$ about $y_0=(x_0,\xi_0)$ with compact closure in
$\R\times\mathsf P\times\{|\xi|<r_f/C_f\}$, such that for $(\hat F,E)\in\hat U\times J$ and
$y=(x,\xi)\in\overline{B^-}$ the point $\mathsf W^u(t_0,y)$ lies in the domain of
$\mathcal P_{s_0,t_0}$ and $\varphi_{n_0d,t_0}(x)$ is defined.
\end{enumerate}
For $(\hat F,E)\in\hat U\times J$ the \emph{frozen past side} and its \emph{label} are
\[
 w^-_{\hat F,E}(y)=\mathcal P_{s_0,t_0}\bigl(\mathsf W^u(t_0,y)\bigr),\qquad
 W^-_{\hat F,E}=w^-_{\hat F,E}(B^-)\subset\widehat{\mathcal V}_{s_0},\qquad
 \pi^-_{\hat F,E}\bigl(w^-_{\hat F,E}(y)\bigr)=\varphi_{n_0d,t_0}(x),
\]
and we put $\ell^-=\pi^-\circ w^-$. A \emph{future germ} is defined symmetrically, with
$w_0\in\hat{\mathcal W}^+$, the data of \ref{ps-b1} for the sign $+$,
$t_0^+=s_0+\tau_0$, the fibres $\mathsf W^s$ and $w^+(y)=\mathcal P_{s_0,t_0^+}
(\mathsf W^s(t_0^+,y))$, $\pi^+(w^+(y))=\varphi_{n_0d,t_0^+}(x)$. The point $w_0$ is the
\emph{base point} of the germ, and $\{\Phi_0^{-t}(w_0):0\le t\le\tau_0\}$
\textup{(}respectively $\{\Phi_0^{t}(w_0):0\le t\le\tau_0\}$\textup{)} is its \emph{arc}. A
\emph{meeting germ} is a past germ and a future germ with the same data
\textup{(i)}, \textup{(ii)}, the same base point $w_0\in\hat{\mathcal W}^-\cap
\hat{\mathcal W}^+$ and the same $\hat U\times J$.
\end{definition}

Condition (iv) can be met: at the centre the solution through $w_0$ is defined on
$[t_0,s_0]$, with values in the margin set on which the frozen Hamiltonians are defined
\textup{(}condition \textup{(ii)}\textup{)}, and $\varphi_{t,t_0}(x_0)$ is defined for
$n_0d\le t\le t_0$ by \ref{ps-b1}; the domains of the transition maps and of the restricted
flow are open, and regular maps are continuous (Lemma~\ref{lem:rc-regular}). Since $\mathsf W^u$ is an embedding, a point
$w\in\widehat{\mathcal V}_{s_0}$ near $w_0$ belongs to $W^-_{\hat F,E}$ if and only if
$\Phi^{-\tau_0}_{\hat F,E}(w)$ lies on a frozen strong unstable fibre
$\mathsf W^u(t_0,x,\xi)$ with $(x,\xi)\in B^-$, and then $\pi^-(w)$ is obtained from the base
$x$ by the frozen restricted flow; this is the description of the framework, with the
slice in place of the section \textup{(}Figure~\ref{fig:germs}\textup{)}. The labels are lifted; at the centre $\pi^-_0(w_0)$ is the
label of $w_0$ read at the index $n_0$.

\input{figures/fig-germs}

\begin{lemma}[frozen sides]\label{lem:sl-sides}
Let a past germ be given. After shrinking $\hat U\times J$ and $B^-$ the following holds for
$(\hat F,E)\in\hat U\times J$.
\begin{enumerate}[label=\textup{(\alph*)},leftmargin=*]
\item $w^-$ is an embedding of class $C^4$ of $B^-$ into $\widehat{\mathcal V}_{s_0}$, regular
with four space derivatives, and $W^-$ is an embedded $C^4$ submanifold of dimension $q+1$.
The map $\ell^-(x,\xi)=\varphi_{n_0d,t_0}(x)$ is a $C^4$ submersion onto an open subset of
$\R\times\mathsf P$, regular with four space derivatives; hence $\pi^-$ is a $C^4$ submersion
of $W^-$, and
\[
 L^-_w=\ker d\pi^-(w)=Dw^-(y)\bigl(\{0\}\times\R^{q-1}\bigr),\qquad w=w^-(y),
\]
has dimension $q-1$.
\item Call $y=(x,\xi)$ \emph{complete} if the frozen restricted solution through $(t_0,x)$ is
defined, with values in $\R\times\mathsf P$, for all times $t\le t_0$. At $w=w^-(y)$ with
$y$ complete,
\[
 (\pi^-)^*\omega=\sigma_*\,\Omega\quad\text{on }T_wW^-,\qquad L^-_w=(T_wW^-)^\Omega .
\]
If the label $\pi^-_0(w_0)$ lies in the interior of the ring \textup{(}read at any
index\textup{)}, then, after shrinking $B^-$, every $y\in B^-$ is complete at the centre.
\item $w^-$ and $\ell^-$ depend on $(\hat F,E)$ only through the restriction of
$\mathcal K_{\hat F,E}$ to $\mathcal R$ and to a neighbourhood of the arc of the germ; this
neighbourhood can be taken arbitrarily small, at the cost of a further shrinking of
$\hat U\times J$ and $B^-$ which depends on it.
\item Let\/ $\mathbb H(w)=\Phi_0^{s_0-s(w)}(w)$ for $w\in\hat{\mathcal S}$ near $w_0$. There
are neighbourhoods $O_{\mathcal S}$ of $w_0$ in $\hat{\mathcal S}$ and $O$ of $w_0$ in
$\widehat{\mathcal V}_{s_0}$ such that\/ $\mathbb H$ is a $C^1$ diffeomorphism of
$O_{\mathcal S}$ onto $O$ with\/ $\mathbb H^*\Omega=d\mathcal A_0|_{\hat{\mathcal S}}$,
$\mathbb H(\hat{\mathcal W}^-\cap O_{\mathcal S})=W^-_0\cap O$, and $\pi^-_0(\mathbb H(w))$ is
the label of $w$ read at the index $n_0$ for $w\in\hat{\mathcal W}^-\cap O_{\mathcal S}$, that
is, the value $b_w(n_0d)$ of the base solution of $w$ \textup{(}Lemma~\ref{lem:ps-bases}(a)\textup{)},
lifted to $\R\times\mathsf P$ near $\pi^-_0(w_0)$; this is also the meaning of the label read
at the index $n_0$ when $n_0$ is not admissible at $w$.
\end{enumerate}
The same holds for future germs, with $\hat{\mathcal W}^+$, the stable fibres, and $t\ge
t_0^+$ in \textup{(b)}.
\end{lemma}

\begin{proof}
(a) By \ref{T4r} the map $\mathsf W^u$ is an embedding which preserves the time; hence
$y\mapsto\mathsf W^u_0(t_0,y)$ is an injective immersion into $\widehat{\mathcal V}_{t_0}$,
and so is $w^-_0$, since $\mathcal P_{s_0,t_0}$ is a diffeomorphism between open subsets of
slices. By \ref{sl-F2} and Lemma~\ref{lem:rc-calculus}, $w^-$ is regular with four space
derivatives; in particular $w^-_{\hat F,E}$ and $Dw^-_{\hat F,E}$ are continuous in
$(\hat F,E,y)$, hence uniformly close on $\overline{B^-}$ to $w^-_0$ and $Dw^-_0$ for
$(\hat F,E)$ near the centre. Then $w^-_{\hat F,E}$ is an injective immersion on
$\overline{B^-}$. Indeed, immersivity is an open condition and $\overline{B^-}$ is compact;
if injectivity failed for $(\hat F_k,E_k)\to(\mathsf eF_0,E_0)$ at points $a_k\ne b_k$, then
for a subsequence $a_k\to a$, $b_k\to b$, and $w^-_0(a)=w^-_0(b)$ gives $a=b$; but
\[
 0=w^-_k(a_k)-w^-_k(b_k)=\int_0^1Dw^-_k\bigl(b_k+\theta(a_k-b_k)\bigr)\,d\theta\,(a_k-b_k),
\]
and the averaged matrix tends to the injective matrix $Dw^-_0(a)$, so $a_k=b_k$ for large
$k$. An injective continuous map on the compact set $\overline{B^-}$ is a homeomorphism onto
its image, so $w^-$ is an embedding of $B^-$ and $W^-$ is an embedded submanifold. The
restricted flow $\varphi_{n_0d,t_0}$ is a $C^4$ diffeomorphism between open subsets of
$\R\times\mathsf P$, so $\ell^-$ is a submersion with $\ker D\ell^-=\{0\}\times\R^{q-1}$,
and $\pi^-=\ell^-\circ(w^-)^{-1}$ on $W^-$.

(b) The proof of Proposition~\ref{prop:ring-sides} uses only \ref{T1r}, \ref{T2r},
\ref{T4r} for the system of the chart and the fact that the coefficients of
$d\vartheta$ are of class $C^1$ on a compact set containing the fibres; it applies to the
frozen chart \ref{sl-F1}, at the points $\mathsf W^u(t,x,\xi)$ with $|\xi|<r_f/C_f$ whose
bases have restricted solutions defined for all earlier times, and at their images under
the flow in the negative time \textup{(}for a twist chart on a restricted chart, in the
coordinates of\/ $\Theta$\textup{)}. We restrict the resulting identity to the tangent
space of the submanifold $\Sigma_{t_0}=\mathsf W^u(t_0,B^-)$ of the slice
$\widehat{\mathcal V}_{t_0}$. On this slice $d\mathcal A$ restricts to $\Omega$ and
$d(p\,da-\widehat{\mathcal H}\,ds)$ to $\omega$, and $\tilde\pi^u$ restricts to the map
$\tilde\pi(\mathsf W^u(t_0,x,\xi))=x$. Hence $\Omega=\sigma\,\tilde\pi^*\omega$ on
$T\Sigma_{t_0}$ at the points with complete parameters, for a chart of $\Reg$ and a fold
chart. For a twist chart on a restricted chart the same argument gives
$d\vartheta_2=\sigma\,\tilde\pi^*\omega$ on the corresponding slice in the coordinates of\/
$\Theta$, and $\Theta^*\Omega=c_2\,d\vartheta_2$ there; so $\Omega=c_2\sigma\,\tilde\pi^*\omega$.
In both cases $\tilde\pi^*\omega=\sigma_*\Omega$ on $T\Sigma_{t_0}$, since $\sigma^2=1$. The
map $\mathcal P=\mathcal P_{s_0,t_0}$ is symplectic, the restricted flow preserves $\omega$
\textup{(}its field has divergence zero\textup{)}, and
$\pi^-\circ\mathcal P=\varphi_{n_0d,t_0}\circ\tilde\pi$ on $\Sigma_{t_0}$. Therefore on
$T_wW^-$
\[
 (\pi^-)^*\omega=(\mathcal P^{-1})^*\tilde\pi^*\varphi_{n_0d,t_0}^*\omega
 =(\mathcal P^{-1})^*\tilde\pi^*\omega=\sigma_*\,(\mathcal P^{-1})^*\Omega=\sigma_*\,\Omega .
\]
Consequently the radical of $\Omega|_{T_wW^-}$ is $\ker d\pi^-(w)=L^-_w$, because
$d\pi^-(w)$ maps $T_wW^-$ onto $\R^2$ and $\omega$ is nondegenerate. The radical is
$T_wW^-\cap(T_wW^-)^\Omega$, and $\dim(T_wW^-)^\Omega=2q-(q+1)=q-1=\dim L^-_w$; so
$L^-_w=(T_wW^-)^\Omega$. If $\pi^-_0(w_0)=\varphi^0_{n_0d,t_0}(x_0)$ lies in the interior of
the ring, then so does $\varphi^0_{n_0d,t_0}(x)$ for $x$ near $x_0$; the ring is invariant
under $f_0^{\pm1}$, so the restricted solution through $(n_0d,\varphi^0_{n_0d,t_0}(x))$ is
defined for all times with values in the suspension (Lemma~\ref{lem:ps-bases}(b), and
Section~\ref{ss:fx-passage} for the fold ring), and $y$ is complete.

(c) The fibres and the restricted flow depend only on $\mathcal K_{\hat F,E}|_{\mathcal R}$ by
\ref{sl-F3}, and $\mathcal P_{s_0,t_0}$ on $\mathsf W^u(t_0,\overline{B^-})$ only on
$\mathcal K_{\hat F,E}$ along the solutions from these points to the slice $s_0$, which lie
in a small neighbourhood of the arc if $B^-$ and $\hat U\times J$ are small.

(d) Since $\mathcal S$ is transversal to $\mathcal X_0$, $\mathbb H$ is a $C^1$ local
diffeomorphism at $w_0$ onto a neighbourhood of $w_0$ in the slice, and
$d\mathbb H(\nu)=D\Phi_0^{s_0-s(w)}\nu-ds(\nu)\,\mathcal X_0$; as
$\iota_{\mathcal X_0}d\mathcal A_0=0$ and $(\Phi^t_0)^*d\mathcal A_0=d\mathcal A_0$, we get
$\mathbb H^*\Omega=d\mathcal A_0|_{\hat{\mathcal S}}$. Let
$\tilde B=\{(t,y):|t-t_0|<\delta,\ y\in B^-\}$ and
$N^-=\Phi_0^{\tau_0}(\mathsf W^u_0(\tilde B))$, an embedded $C^1$ submanifold of dimension
$q+2$ which contains $W^-_0$, with $N^-\cap\widehat{\mathcal V}_{s_0}=W^-_0$. For
$p=\mathsf W^u_0(t,x,\xi)$ with $(t,x,\xi)\in\tilde B$ and small $r\ge0$, \ref{T4r} with the
time reversed gives $\Phi^{-r}_0(p)=\mathsf W^u_0(t-r,\varphi_{t-r,t}(x),\xi(r))$ with
$\xi(r)\to\xi$ as $r\to0$; so the curve $r\mapsto\Phi_0^{-r}(z)$, $r\ge0$, stays in $N^-$ for
$z\in N^-$ and small $r$, and its one-sided derivative $-\mathcal X_0(z)$ is tangent to $N^-$.
Thus $\mathcal X_0$ is tangent to $N^-$, and $N^-$ is locally invariant under the flow in both
directions: in a submanifold chart the restriction of $\mathcal X_0$ is a continuous field,
which has local integral curves in $N^-$ through every point by Peano's theorem
\cite[Chapter~II, Theorem~2.1]{Hartman02}; they are integral curves of $\mathcal X_0$,
hence orbits of
$\Phi_0^t$ by uniqueness. On $N^-$ let $\beta(z)\in\R\times\mathsf P$ be the base of
$\Phi^{-\tau_0}_0(z)$ on its fibre. By \ref{T4r} with the time reversed,
$\beta(\Phi^{-r}_0z)=\varphi_{s(z)-\tau_0-r,s(z)-\tau_0}(\beta(z))$ for small $r\ge0$; applying
this to $\Phi^r_0z\in N^-$ we get the same identity for small $r<0$. So the restricted
solution through $(s(z)-\tau_0,\beta(z))$ is constant along the orbits in $N^-$.

Now let $N^-_{\max}$ be the set of the points $z$ near $w_0$ for which
$\Phi_0^{-\tau_{\max}}(z)$ lies on a strong unstable fibre with the parameters near those of
$\Phi_0^{-\tau_{\max}}(w_0)$; as above it is an embedded $C^1$ submanifold of dimension $q+2$.
By \ref{T4r} with the time reversed over the time $\tau_{\max}-\tau_0\ge0$, $N^-\subset
N^-_{\max}$ near $w_0$, so $N^-$ is open in $N^-_{\max}$ by the invariance of domain, and
there is a neighbourhood $O'$ of $w_0$ with $N^-_{\max}\cap O'\subset N^-$. By
Lemma~\ref{lem:ps-bases}(a) and the continuity of $\Phi_0^{-\tau_{\max}}$, the points of
$\hat{\mathcal W}^-$ near $w_0$ lie in $N^-_{\max}\cap O'$, hence in $N^-$. By the local
invariance, $\mathbb H$ maps $\hat{\mathcal W}^-\cap O_{\mathcal S}$ into
$N^-\cap\widehat{\mathcal V}_{s_0}=W^-_0$ for a small $O_{\mathcal S}$; it is an injective
immersion between manifolds of dimension $q+1$, so its image is open in $W^-_0$, and
shrinking $O$ we obtain $\mathbb H(\hat{\mathcal W}^-\cap O_{\mathcal S})=W^-_0\cap O$. For
$w\in\hat{\mathcal W}^-$ near $w_0$, \ref{T4r} over the time $\tau_{\max}-\tau_0$ shows that
the base solution $b_w$ of Lemma~\ref{lem:ps-bases}(a) is the restricted solution through
$(s(w)-\tau_0,\beta(w))$; by the invariance along orbits it is also that through
$(t_0,\beta(\mathbb H(w)))$. Hence $\pi^-_0(\mathbb H(w))$ is the lift of $b_w(n_0d)$ near
$\pi^-_0(w_0)$, which is the label of $w$ read at the index $n_0$ by
Lemma~\ref{lem:ps-bases}(a) when $n_0$ is admissible at $w$; by the choice of the lift $x_0$
in Definition~\ref{def:sl-germ}\,(iii) this holds in $\R\times\mathsf P$ at $w=w_0$. The future
germs are treated in the same way.
\end{proof}

\begin{remark}\label{rem:sl-complete}
The identities of (b) are used below only at the centre, near base points whose labels lie
in the interior of the ring, where (b) gives the completeness; the charts are defined for
all $(\hat F,E)$ without them. \textup{(}Along the probe paths they are moreover transported
by the symplectic maps $\Theta_\epsilon$ of Lemma~\ref{lem:sl-move}, for the twist charts of\/
$\Reg$ as well as for those on restricted charts.\textup{)} For the twist charts of
Proposition~\ref{prop:ring-normal} the
identity of (b) holds at every point: in the proof of that proposition the fibres are those
of the cut-off system \eqref{eq:hyp-cut}, whose restricted system is defined for all times on
the whole extended graph, and on slices neither the Hamiltonian nor the cut-off enters
the forms $\Omega$, $\omega$. The fibres of the frozen charts of
Proposition~\ref{prop:pb-twist} are also fibres of a cut-off system
\textup{(}Lemma~\ref{lem:pb-elim}\textup{)}; we do not use the identity away from the
centre.
\end{remark}

\subsection{Moving one side}\label{ss:sl-move}

\begin{lemma}[moving one side]\label{lem:sl-move}
Let a past germ with base point $w_0$ be given, and let $\mathfrak g_1,\dots,\mathfrak g_N$ be
further germs \textup{(}past or future, with the same data \textup{(i)}, \textup{(ii)}\textup{)}
with base points $w_1,\dots,w_N$ such that each $\mathfrak g_i$ either is the future germ
at $w_0$ or satisfies $\Xi_0(w_0)\notin\Xi_0(\{\Phi^t_0(w_i):|t|\le\tau_{\max}\})$, and let
$\mathcal N_0$ be a neighbourhood of\/ $\Xi_0(w_0)$. There are a neighbourhood $O$ of $w_0$
in $\widehat{\mathcal V}_{s_0}$ and, after shrinking $B^-$ and the parameter balls of the
$\mathfrak g_i$, for every function $h$ of class $C^\infty$ on $O$ a $C^\infty$ curve
$\epsilon\mapsto\hat F_\epsilon$ in $Y$ with $\hat F_0=\mathsf eF_0$, whose tangent $\hat P_h$
is linear in $h$ and vanishes outside a compact subset of\/ $\T^n\times\mathcal U^\varrho$
which is contained in $\mathcal N_0$, does not contain $\Xi_0(w_0)$ and is disjoint from
$\Xi_0(\overline{\mathcal R})$ \textup{(}it lies near a short arc of the physical orbit
just before $\Xi_0(w_0)$\textup{)}, such that the following holds with $E=E_0$.
\begin{enumerate}[label=\textup{(\alph*)},leftmargin=*]
\item The frozen objects $\imath$, $\mathsf W^s$, $\mathsf W^u$, $\varphi$, $f$ of
$(\hat F_\epsilon,E_0)$ are those of the centre for all $\epsilon$.
\item There are symplectic $C^4$
diffeomorphisms $\Theta_\epsilon$ of $O$ onto open subsets of the slice, of class $C^1$ in
$(\epsilon,v)$ together with their $v$-derivatives of orders at most four, with
$\Theta_0=\id$ and $\partial_\epsilon\Theta_\epsilon|_{\epsilon=0}=X_h$, such that
$w^-_{\hat F_\epsilon,E_0}=\Theta_\epsilon\circ w^-_0$ and
$\ell^-_{\hat F_\epsilon,E_0}=\ell^-_0$; thus
$W^-_{\hat F_\epsilon,E_0}=\Theta_\epsilon(W^-_0)$ and
$\pi^-_{\hat F_\epsilon,E_0}\circ\Theta_\epsilon=\pi^-_0$ on $W^-_0$.
\item The maps $w^\pm$ and $\ell^\pm$ of the germs $\mathfrak g_1,\dots,\mathfrak g_N$ are those
of the centre for all $\epsilon$.
\item Consequently the first variations are
\[
 \dvar\bigl(D^\alpha_yw^-\bigr)=D^\alpha_y\bigl(X_h\circ w^-_0\bigr),\qquad
 \dvar\bigl(D^\alpha_y\ell^-\bigr)=0\qquad(|\alpha|\le4),
\]
and the first variations of\/ $\imath$, $\mathsf W^{s}$, $\mathsf W^u$, $\varphi$, $f$ and of
the maps of\/ $\mathfrak g_1,\dots,\mathfrak g_N$ and their space derivatives vanish.
\end{enumerate}
For a future germ the same holds, with the past germ at $w_0$ in place of the future germ in
the hypothesis on the germs $\mathfrak g_i$, with the probe on the arc just after the section
and with $\partial_\epsilon\Theta_\epsilon|_{\epsilon=0}=-X_h$, $\dvar w^+=-X_h\circ w^+_0$.
\end{lemma}

Here $\dvar\Psi$ denotes $\partial_\epsilon\Psi(\hat F_\epsilon,\cdot,E_0)|_{\epsilon=0}$,
which is the first variation $\dvar\Psi(\mathsf eF_0,\cdot,E_0)[\hat P_h]$ of a regular map
$\Psi$ by Corollary~\ref{lem:rc-curve}. The first variations commute with the space
derivatives, because the latter are regular, hence of class $C^1$ in $(\epsilon,y)$ along
the curve.

\input{figures/fig-side-move}

\begin{proof}
\emph{Choice of the place.} By \ref{sl-V0} and the compactness of
$\Xi_0(\overline{\mathcal R})$ there is $t_2\in(0,\tau_0)$ such that the points
$\Xi_0(\Phi_0^{-t}(w_0))$, $0\le t\le t_2$, do not lie in $\Xi_0(\overline{\mathcal R})$, nor
in the compact sets $\Xi_0(\{\Phi^t_0(w_i):|t|\le\tau_{\max}\})$ for the germs
$\mathfrak g_i$ other than the future germ at $w_0$, and lie in $\mathcal N_0$. Put
$t_3=t_2/3$ and $t_4=2t_2/3$ \textup{(}Figure~\ref{fig:side-move}(a)\textup{)}. By \ref{sl-V1} the physical arc
$a_{34}=\Xi_0(\{\Phi_0^{-t}(w_0):t_3\le t\le t_4\})$ is disjoint from the compact sets
$\Gamma_-=\Xi_0(\{\Phi_0^{-t}(w_0):t_2\le t\le\tau_0\})$ and
$\Gamma_+=\Xi_0(\{\Phi_0^{t}(w_0):0\le t\le\tau_{\max}\})$. Let $\mathcal N$ be a
neighbourhood of $a_{34}$ in $\T^n\times\mathcal U^\varrho$, contained in $\mathcal N_0$,
whose closure is disjoint from $\Xi_0(\overline{\mathcal R})$, $\Gamma_-$, $\Gamma_+$ and the
physical arcs of the $\mathfrak g_i$ other than the future germ at $w_0$; note
$\Xi_0(w_0)\in\Gamma_+$. Shrinking $B^-$ and the parameter balls
of the $\mathfrak g_i$, we may assume, by continuity and compactness, that the physical
images of the following solutions of the central system do not meet $\overline{\mathcal N}$:
the solutions from the points $\mathsf W^u_0(t_0,y)$, $y\in\overline{B^-}$, up to the slice
$s_0-t_2$, and the solutions which define the maps of the germs $\mathfrak g_i$
\textup{(}from their fibres to their slices\textup{)}.

\emph{Unrestricted charts.} Let $\hat F_\epsilon$ be the curve of \ref{sl-F4} with
$v_1=w_0$, $s_1=s_0$, $s'=s_0-t_2$, the numbers $t_3,t_4$, the set $\mathcal N$ and the
function $h$; let $\mathcal K_\epsilon=\mathcal K_{\hat F_\epsilon,E_0}$. Since
$\mathcal K_\epsilon=\mathcal K_0$ at the points whose physical image is not in
$\mathcal N$, in particular on $\mathcal R$, assertion (a) follows from \ref{sl-F3}. The
solutions listed at the end of the first step are solutions of $\mathcal K_\epsilon$ as well,
since $\mathcal K_\epsilon=\mathcal K_0$ along them; this gives (c), the maps of the
$\mathfrak g_i$ being built from the fibres, the restricted flow and these solutions. It also
gives $\mathcal P^\epsilon_{s_0-t_2,t_0}=\mathcal P^0_{s_0-t_2,t_0}$ on
$\mathsf W^u_0(t_0,\overline{B^-})$, and hence
\[
 w^-_{\hat F_\epsilon,E_0}(y)=\mathcal P^\epsilon_{s_0,s_0-t_2}\,\mathcal P^0_{s_0-t_2,t_0}\,
 \mathsf W^u_0(t_0,y)=\Theta_\epsilon\bigl(w^-_0(y)\bigr),\qquad
 \Theta_\epsilon=\mathcal P^\epsilon_{s_0,s_0-t_2}\circ\bigl(\mathcal P^0_{s_0,s_0-t_2}\bigr)^{-1}.
\]
The maps $\Theta_\epsilon$ are symplectic, have the stated regularity by \ref{sl-F2} along the
$C^\infty$ curve, and $\partial_\epsilon\Theta_\epsilon|_{\epsilon=0}=X_h$ by \ref{sl-F4}. The
label is unchanged because the restricted flow is. This proves (b), and (d) follows by
differentiation.

\emph{Restricted charts.} Let $\hat F_\epsilon$ be the curve of \ref{sl-F5} with $v_1=w_0$,
$s_1=s_0$, $s'=s_0-t_2$, the numbers $t_3$, $t_4$, the function $h$, and a neighbourhood\/
$\mathcal N_1$ of the point $\Phi_0^{-(t_3+t_4)/2}(w_0)$ the physical image of whose closure
lies in\/ $\mathcal N$; the arc is injective by \ref{sl-V1}. Along this curve
$\mathcal K_\epsilon=\mathcal K_0+\epsilon\,\mathsf g$ with a function\/ $\mathsf g$ supported
in\/ $\mathcal N_1$, so $\mathcal K_\epsilon=\mathcal K_0$ at the points whose physical image
is not in\/ $\mathcal N$, in particular on\/ $\mathcal R$, the frozen objects in (a) are
those of the centre, and
$\partial_\epsilon\mathcal P^\epsilon_{s_0,s_0-t_2}|_{\epsilon=0}=X_h\circ
\mathcal P^0_{s_0,s_0-t_2}$, all by \ref{sl-F5}. The argument for the unrestricted charts
applies without changes and gives (a)--(d). We add the computation which is behind the last
formula, in the notation of Lemma~\ref{lem:pb-normal}\,(e).
Let $\rho\ge0$ be a $C^\infty$ function on $\R$ with integral one, whose support is a short
interval $I_\rho\subset(-t_4,-t_3)$ about $-(t_3+t_4)/2$, and let $\chi$ be a $C^\infty$
function on the lifted domain of the restricted chart, equal to one near the piece
$\{\Phi^{t}_0(w_0):t\in I_\rho\}$ of the arc, with compact support in\/ $\mathcal N_1$. The
function
$\mathsf g(v,s)=\chi(v,s)\,\rho(s-s_0)\,h\bigl(\mathcal P^0_{s_0,s}(v)\bigr)$, continued with
the period $d$, is of class $C^b$, because the transition maps of\/
$\widehat{\mathcal H}_{1,0}$ are; it is the function of Lemma~\ref{lem:pb-normal}\,(e) with
$\psi_1=\rho(\cdot-s_0)$ and\/ $\mathsf q=h$. The first variation of the transition maps
$\mathcal P^\epsilon_{s_0,s_0-t_2}$ of\/ $\widehat{\mathcal H}_{1,0}+\epsilon\,\mathsf g$ is
given by the formula of the
variation of constants: if $\nu(s)=\partial_\epsilon\mathcal P^\epsilon_{s,s_0-t_2}(v)|_0$,
then $\nu'=DX_{\widehat{\mathcal H}_{1,0}}\,\nu+X_{\mathsf g(\cdot,s)}$ along the central
solution,
$\nu(s_0-t_2)=0$, hence
\begin{gather*}
 \partial_\epsilon\mathcal P^\epsilon_{s_0,s_0-t_2}(v)\big|_{\epsilon=0}
 =\int_{s_0-t_2}^{s_0}D\mathcal P^0_{s_0,s}\,X_{\mathsf g(\cdot,s)}\bigl(\mathcal P^0_{s,s_0-t_2}
 v\bigr)
 \,ds=X_{\bar h}\bigl(\mathcal P^0_{s_0,s_0-t_2}v\bigr),\\
 \bar h=\int_{s_0-t_2}^{s_0}\mathsf g\bigl(\mathcal P^0_{s,s_0}(\cdot),s\bigr)\,ds ,
\end{gather*}
by the transport of Hamiltonian fields. Near $w_0$ we have $\chi=1$ at the points
$(\mathcal P^0_{s,s_0}v,s)$ with $\rho(s-s_0)\ne0$, so $\bar h=h$, and
$\partial_\epsilon\Theta_\epsilon|_{\epsilon=0}=X_h$.

\emph{Future germs.} The place is chosen as in the first step, with the forward arc: by
\ref{sl-V0}, \ref{sl-V1} there is $t_2\in(0,\tau_0)$ such that the points
$\Xi_0(\Phi_0^{t}(w_0))$, $0\le t\le t_2$, lie in $\mathcal N_0$ and do not lie in
$\Xi_0(\overline{\mathcal R})$ nor in the physical arcs of the germs $\mathfrak g_i$ other than
the past germ at $w_0$; with $t_3=t_2/3$, $t_4=2t_2/3$, the physical arc
$\Xi_0(\{\Phi_0^{t}(w_0):t_3\le t\le t_4\})$ is disjoint from
$\Xi_0(\{\Phi_0^{t}(w_0):t_2\le t\le\tau_0\})$ and from
$\Xi_0(\{\Phi_0^{-t}(w_0):0\le t\le\tau_{\max}\})$, and $\mathcal N$ and the shrinkings are
chosen accordingly. We apply \ref{sl-F4}, respectively \ref{sl-F5}, with
$v_1=\Phi_0^{t_2}(w_0)$, $s_1=s_0+t_2$, $s'=s_0$ and the function
$h_1=h\circ(\mathcal P^0_{s_0+t_2,s_0})^{-1}$, the arc $\{\Phi^{-t}_0(v_1):t_3\le t\le t_4\}$
lying just after the section. Then
$w^+_\epsilon=(\mathcal P^\epsilon_{s_0+t_2,s_0})^{-1}\mathcal P^0_{s_0+t_2,s_0}\circ w^+_0$,
and $\partial_\epsilon\Theta_\epsilon|_0=-(D\mathcal P^0)^{-1}X_{h_1}\circ\mathcal P^0=-X_h$.
The rest is the same.
\end{proof}

\begin{corollary}\label{cor:sl-move}
In the situation of Lemma~\ref{lem:sl-move}, for a past germ and $y\in B^-$:
\begin{enumerate}[label=\textup{(\roman*)},leftmargin=*]
\item for the linear function $h(v)=-\Omega_{w_0}(\nu,v-w_0)$, $\nu\in\R^{2q}$, the point of
the side over $y_0$ moves with the velocity $\dvar w^-(y_0)=X_h(w_0)=\nu$, an arbitrary vector;
\item for a quadratic polynomial $h$ with $dh(w_0)=0$, $\dvar w^-(y_0)=0$ and
$\dvar Dw^-(y_0)=A\,Dw^-_0(y_0)$ with $A=DX_h(w_0)$; in particular the tangent space and the
kernel $L^-_{w_0}$ are moved by $A$. The map $h\mapsto A$ is onto the symplectic Lie algebra
of $(\R^{2q},\Omega_{w_0})$, and
\[
 \Omega_{w_0}(A\nu,\nu')=-D^2h(w_0)[\nu,\nu'] ;
\]
\item the label is transported with the side: $\dvar\ell^-=0$, and
$\pi^-_{\hat F_\epsilon,E_0}\circ\Theta_\epsilon=\pi^-_0$ on $W^-_0$.
\end{enumerate}
\end{corollary}

\begin{proof}
(i) $dh(w_0)=-\Omega_{w_0}(\nu,\cdot)$, so $X_h(w_0)=\nu$. (ii) Differentiating
$\Omega_v(X_h(v),\nu')=-dh(v)\nu'$ at $w_0$, where $X_h(w_0)=0$, gives the formula for $A$;
since $D^2h(w_0)$ is an arbitrary symmetric form and $\Omega_{w_0}$ is nondegenerate, $A$ is
an arbitrary element of the symplectic Lie algebra. The rest is Lemma~\ref{lem:sl-move}(d),
(b).
\end{proof}

\begin{lemma}[separation of positions]\label{lem:sl-sep}
Let $w\ne w'$ be points of the lifted traces of a passage with $|s(w)-s(w')|<d$. Then
$\Xi_0(w)\notin\Xi_0(\{\Phi^t_0(w'):|t|\le\tau_{\max}\})$. In particular germs with the base
points $w$ and $w'$ satisfy the hypothesis of Lemma~\ref{lem:sl-move} with respect to each
other.
\end{lemma}

\begin{proof}
The points $w,w'$ of $\hat{\mathcal S}$ project to points of $\mathcal S$; if the projections
coincided, then $w'=T_d^kw$ with $|k|d=|s(w')-s(w)|<d$, so $k=0$ and $w=w'$. Suppose
$\Xi_0(w)=\Xi_0(\Phi_0^t(w'))$ with $|t|\le\tau_{\max}$. This point lies in $\Xi_0(\mathcal S)$
and on the physical image of the arc of $w'$, so by \ref{sl-V1} it is $\Xi_0(w')$. By the
injectivity of\/ $\Xi_0$ on $\mathcal S$ the projections of $w$ and $w'$ to $\mathcal S$
coincide, which was excluded.
\end{proof}

\smallskip\noindent\textbf{Charts.} Each chart below is a map $\hat Q$ on
$\hat U\times B\times J$ built from the maps $w^\pm$, $\ell^\pm$, $f$ of finitely many germs
by algebraic operations, derivatives with respect to the unknowns and the implicit function
theorem; its probes are the tangents $\hat P_h$ of Lemma~\ref{lem:sl-move} for finitely many
functions $h$. Such a map is regular by \ref{sl-F2} and Lemma~\ref{lem:rc-calculus}. It
satisfies the locality \textup{(R1)} of Definition~\ref{def:rc-chart}: by
Lemma~\ref{lem:sl-sides}(c) it depends on $\hat F$ only through $\mathcal K_{\hat F,E}$ on a
compact subset of $\widetilde{\mathcal V}$, hence by \ref{sl-F3} only through the
restriction of $\hat F$ to a set whose closure is a compact subset of\/
$\T^n\times\mathcal U^\varrho$ \textup{(}for a restricted chart, by the last sentence of
\ref{sl-F3}\textup{)}, and the probes vanish outside compact
subsets of $\T^n\times\mathcal U^\varrho$. Hence it is a route chart as soon as the rank
condition \textup{(R2)} holds at the centre: the matrix of
$(s,\xi)\mapsto\sum s_\nu\dvar\hat Q[\hat P_\nu]+D_x\hat Q\,\xi$ is continuous on the
domain \textup{(}Lemma~\ref{lem:rc-regular}\textup{)}, so a nonzero minor at the centre
stays nonzero after shrinking the domain. In each case we state the centre configuration,
the unknowns, the equations, the probes, the rank at the centre and the detection property.

\subsection{Common lines of the kernels}\label{ss:sl-M1}

\begin{lemma}\label{lem:sl-transverse}
Let a meeting germ be given and let $w=w^-(y^-)=w^+(y^+)$ be a common point of the frozen
sides at which the identities of Lemma~\ref{lem:sl-sides}\textup{(b)} hold for both sides.
Then $W^-$ and $W^+$ are transverse at $w$ if and only if $L^-_w\cap L^+_w=0$. If $q=1$,
then $L^\pm=0$, the sides are open subsets of the slice, and they are transverse at every
common point.
\end{lemma}

\begin{proof}
Since $\Omega_w$ is nondegenerate, $T_wW^-+T_wW^+$ is the whole tangent space if and only if
its $\Omega$-orthogonal $(T_wW^-)^\Omega\cap(T_wW^+)^\Omega=L^-_w\cap L^+_w$ is zero. For
$q=1$ the sides have dimension $q+1=2=2q$.
\end{proof}

At the centre the identities hold near meetings whose labels lie in the interior of the
ring, and by Lemma~\ref{lem:sl-sides}(d) the transversality of the sides in the slice is
equivalent to that of the traces in the section, $\mathbb H$ being a diffeomorphism which
maps the traces onto the sides and the kernels of the labels onto the kernels. Thus at the
centre a violation of \ref{M1} at a point of the meeting set with labels in $\Int\fA_0$ is a
point with $L^-\cap L^+\ne0$, and for $q=1$ there is no such violation.

\begin{proposition}[common line of the kernels]\label{prop:sl-M1}
Let $q\ge2$ and let a meeting germ be given whose base point is a configuration of type M1
at the centre: $L^-_0\cap L^+_0$ contains a line $\ell_0$ at $w_0$. There is a route chart
$\hat Q$ of order $4q-2$ for $\varrho$ with $4q-1$ probes, defined on $\hat U\times B\times J$,
with the
following detection property: for every $(\hat F,E)\in\hat U\times J$, every common point
$w=w^-(y^-)=w^+(y^+)$ with $y^\pm$ in the balls $B'^\pm$ below, and every line
$\ell\subset L^-_w\cap L^+_w$ whose affine coordinates lie in the balls $B_\eta^\pm$ below,
the corresponding point of $B$ is a zero of $\hat Q(\hat F,\cdot,E)$.
\end{proposition}

\begin{proof}
\emph{Unknowns.} By Lemma~\ref{lem:sl-sides}(a), $L^\pm_w=\partial_\xi w^\pm(y^\pm)\R^{q-1}$,
and $\partial_\xi w^\pm(y^\pm)$ is injective. Choose $\eta^-_0\ne0$ with
$a_0=\partial_\xi w^-_0(y^-_0)\eta^-_0\in\ell_0$, and $\eta^+_0$ with
$\partial_\xi w^+_0(y^+_0)\eta^+_0=a_0$. Let $H^\pm\subset\R^{q-1}$ be the orthogonal
complements of $\eta^\pm_0$, identified with $\R^{q-2}$, and $B^\pm_\eta$ small balls about
$0$ in $H^\pm$; a line $\R\,\partial_\xi w^\pm(y^\pm)\eta$ has the affine coordinate
$\eta'\in H^\pm$ if $\eta\in\R^\times(\eta^\pm_0+\eta')$. The unknowns are
$x=(y^-,\eta^-,y^+,\eta^+)\in B=B'^-\times B^-_\eta\times B'^+\times B^+_\eta$, where
$B'^\pm\subset B^\pm$ are small balls about $y^\pm_0$; their number is
$2(q+1)+2(q-2)=4q-2$.

\emph{Equations.} Let $\lambda_0$ be a linear form on $\R^{2q}$ with $\lambda_0(a_0)=1$ and
$\Pi_1:\R^{2q}\to\R^{2q-1}$ a linear surjection with kernel $\R a_0$. Put
$a(x)=\partial_\xi w^-(y^-)(\eta^-_0+\eta^-)$, $b(x)=\partial_\xi w^+(y^+)(\eta^+_0+\eta^+)$;
after shrinking, $\lambda_0(a),\lambda_0(b)>\frac12$ on the domain. Let
\[
 \hat Q(\hat F,x,E)=\Bigl(w^-(y^-)-w^+(y^+),\ \Pi_1\Bigl(\frac{a}{\lambda_0(a)}
 -\frac{b}{\lambda_0(b)}\Bigr)\Bigr)\in\R^{2q}\times\R^{2q-1}=\R^{4q-1} .
\]
It vanishes at $x_0=(y^-_0,0,y^+_0,0)$ at the centre.

\emph{Detection.} If $w^-(y^-)=w^+(y^+)$ and the line $\ell$ has the affine coordinates
$\eta^\pm$, then $a$ and $b$ both span $\ell$, so $a/\lambda_0(a)=b/\lambda_0(b)$. Conversely
a zero is such a configuration, since $\Pi_1$ is injective on $\ker\lambda_0$, which does not
contain $a_0$.

\emph{Probes and rank.} We use the probes of Lemma~\ref{lem:sl-move} for the past germ. By
(d) of that lemma, at the centre and at $x_0$,
$\dvar(w^-(y^-)-w^+(y^+))=X_h(w_0)$, $\dvar a=DX_h(w_0)a_0$, $\dvar b=0$, hence
\[
 \dvar\hat Q[\hat P_h]=\bigl(X_h(w_0),\ \Pi_1\bigl(DX_h(w_0)a_0\bigr)\bigr),
\]
because $\dvar(a/\lambda_0(a))=\dvar a-\lambda_0(\dvar a)\,a_0$ and $\Pi_1a_0=0$. By
Corollary~\ref{cor:sl-move}(i), $2q$ linear functions $h$ give first components forming a
basis of $\R^{2q}$. For a quadratic $h$ with $dh(w_0)=0$ the first component vanishes and
$DX_h(w_0)=A$ is an arbitrary element of the symplectic Lie algebra; since
$\Omega_{w_0}(Aa_0,\cdot)=-D^2h(w_0)[a_0,\cdot]$ is an arbitrary linear form for $a_0\ne0$,
$Aa_0$ is an arbitrary vector, and $2q-1$ quadratic functions give second components forming
a basis of $\R^{2q-1}$. The resulting matrix is block triangular with invertible diagonal
blocks, so the rank at the centre is $4q-1$, and $\hat Q$ is a route chart after shrinking.
\end{proof}

\subsection{The meeting surface and the density}\label{ss:sl-surface}

\begin{lemma}[frozen meeting surface]\label{lem:sl-surface}
Let a meeting germ be given such that $W^-_0$ and $W^+_0$ are transverse at $w_0$, and let
$\Pi:\R^{2q}\to\R^2$ be linear and invertible on $T_{w_0}W^-_0\cap T_{w_0}W^+_0$. After
shrinking $\hat U\times J$ and $B^\pm$ there are an open disc $D$ about $\Pi(w_0)$, balls
$B'^\pm\subset B^\pm$ about $y^\pm_0$ and, for $(\hat F,E)\in\hat U\times J$, maps
$Y^\pm:D\to B'^\pm$ with the following properties.
\begin{enumerate}[label=\textup{(\alph*)},leftmargin=*]
\item $Z=w^-\circ Y^-=w^+\circ Y^+$ satisfies $\Pi\circ Z=\id_D$; $Y^\pm$ and $Z$ are of class
$C^4$ and regular with four space derivatives. If\/ $y^\pm\in B'^\pm$,
$w^-(y^-)=w^+(y^+)$ and $\Pi(w^-(y^-))\in D$, then $y^\pm=Y^\pm(\Pi(w^-(y^-)))$. The sides are
transverse at every point of the \emph{frozen meeting surface} $M=Z(D)$, and
$T_{Z(u)}M=T_{Z(u)}W^-\cap T_{Z(u)}W^+$.
\item The labels on the surface are $P^\pm=\pi^\pm\circ Z=\ell^\pm\circ Y^\pm$. The
\emph{density} $j$ and the function $j^+$ are
\[
 j=\omega(\partial_1P^-,\partial_2P^-),\qquad j^+=\omega(\partial_1P^+,\partial_2P^+),
\]
so that $(P^-)^*\omega=j\,du_1\wedge du_2$. They are regular with three space derivatives,
and $\Sigma=\{j=0\}$.
\item Let $u\in D$ be such that the identities of Lemma~\ref{lem:sl-sides}\textup{(b)} hold
for both sides at $Z(u)$. Then
\[
 j(u)=j^+(u)=\sigma_*\,\Omega\bigl(\partial_1Z(u),\partial_2Z(u)\bigr),
\]
that is, $(\pi^+)^*\omega=(\pi^-)^*\omega=\sigma_*\,\Omega$ on $T_{Z(u)}M$. If moreover $j(u)=0$,
then $DP^-(u)$ and $DP^+(u)$ have rank one, their kernels are $DZ(u)^{-1}k^\pm$, and
$k^\pm=T_{Z(u)}M\cap L^\pm$ are two distinct lines.
\item Let $u_e\in D$ with $j_0(u_e)\ne0$. After shrinking there are a neighbourhood $D_e$ of
$u_e$ and an open set $\mathcal D_e\ni P^-_0(u_e)$ such that $P^-$ maps $D_e$ diffeomorphically
onto a set containing $\mathcal D_e$, and the \emph{frozen branch}
$S_{\hat F,E}=P^+\circ(P^-|_{D_e})^{-1}$ on $\mathcal D_e$ is regular with four space
derivatives. At the points where \textup{(c)} applies, $S^*\omega=\omega$.
\end{enumerate}
\end{lemma}

\begin{proof}
(a) Consider the map $\Phi(y^-,y^+,u)=(w^-(y^-)-w^+(y^+),\ \Pi w^-(y^-)-u)$ with values in
$\R^{2q}\times\R^2$. Its derivative with respect to $(y^-,y^+)$ is
$\mathsf L(b^-,b^+)=(Dw^-b^--Dw^+b^+,\ \Pi Dw^-b^-)$, a square matrix of size $2q+2$. It is
injective at the centre point: if $\mathsf L(b^-,b^+)=0$, then $Dw^-b^-=Dw^+b^+$ lies in
$T_{w_0}W^-_0\cap T_{w_0}W^+_0$, which has dimension $2$ by the transversality, and $\Pi$ of it
vanishes, so $Dw^-b^-=0$ and $b^\pm=0$ since $w^\pm$ are immersions. By the implicit function
theorem for regular maps (Lemma~\ref{lem:rc-calculus}) we obtain $D$, $B'^\pm$ and the
regular solution $Y^\pm$ with the uniqueness property. Along a $C^\infty$ curve in $\hat U$
the derivatives of $\Phi$ with respect to $(y^\pm,u)$ of orders at most four are of class
$C^1$; differentiating $\Phi(Y^-,Y^+,u)=0$ we express $D^k_uY^\pm$, $k\le4$, as polynomials in
these derivatives, in $\mathsf L^{-1}$ and in $D^{i}_uY^\pm$, $i<k$, which gives the regularity
with four space derivatives by induction. If $\mathsf L$ is invertible at a point, then the
kernel of $(b^-,b^+)\mapsto Dw^-b^--Dw^+b^+$ is mapped injectively into $\R^2$, so it has
dimension at most two and the sides are transverse; after shrinking, $\mathsf L$ is invertible
on the whole domain. The tangent space of $M$ is the image of this kernel.

(b) $\ell^\pm$ and $Y^\pm$ are regular with four space derivatives, so $P^\pm$ are, and $j$,
$j^+$ involve first derivatives of $P^\pm$.

(c) By the identities, $(P^-)^*\omega=Z^*(\pi^-)^*\omega=\sigma_*Z^*\Omega$, and the same for
$P^+$. If $j(u)=0$, then $DP^-(u)$ is not invertible and $k^-=\ker d\pi^-\cap T_{Z(u)}M\ne0$;
likewise $k^+\ne0$, since $j^+(u)=0$. If $k^-=T_{Z(u)}M$, then $k^+\subset L^-\cap L^+$,
contradicting Lemma~\ref{lem:sl-transverse}; so $k^-$ is a line, and so is $k^+$. They are
distinct for the same reason.

(d) The inverse function theorem with parameters, as in (a), applied to $P^-$ near $u_e$.
Where \textup{(c)} applies, $(P^+)^*\omega=(P^-)^*\omega$, hence $S^*\omega=\omega$.
\end{proof}

The labels $P^\pm$ are read at the indices $n^\pm_0$ of the two germs; the branch for the
labels read at the index $0$ is $f^{-n^+_0}\circ S\circ f^{n^-_0}$
\textup{(}Remark~\ref{rem:wd-reading}\textup{)}.

\begin{lemma}[first variations on the surface]\label{lem:sl-firstvar}
In the situation of Lemma~\ref{lem:sl-surface} let $u_1\in D$, $z_1=Z_0(u_1)$, and assume
that the identities of Lemma~\ref{lem:sl-sides}\textup{(b)} hold for both sides at the
centre on neighbourhoods of $z_1$ in $W^\pm_0$. Consider the probe of
Lemma~\ref{lem:sl-move} for the past germ with a function $h$ of class $C^\infty$ on the set
$O$ of that lemma, and assume that the points $Y^\pm_0(u_1)$ lie in the balls $B^\pm$ as
shrunk in that lemma \textup{(}this holds at the base point, $u_1=\Pi(w_0)$, and at every
$u_1\in D$ if the surface is formed after these shrinkings\textup{)}.
There is a linear map $\mathcal A(u):\R^{2q}\to T_{Z_0(u)}W^+_0\cap\ker\Pi$, of class $C^3$ in
$u$ near $u_1$ and vanishing on $T_{Z_0(u)}W^-_0$, such that near $u_1$
\begin{gather*}
 \dvar Z=\mathcal A\,(X_h\circ Z_0),\qquad
 \dvar P^-=d\pi^-_0\bigl(\dvar Z-X_h\circ Z_0\bigr),\qquad\dvar P^+=d\pi^+_0(\dvar Z),\\
 \dvar j=\dvar j^+=\sigma_*\Bigl(\partial_1\bigl[\Omega(\dvar Z,\partial_2Z_0)\bigr]
 -\partial_2\bigl[\Omega(\dvar Z,\partial_1Z_0)\bigr]\Bigr),
\end{gather*}
where $\Omega$ is evaluated at $Z_0(u)$; here $\dvar Z-X_h\circ Z_0$ is tangent to $W^-_0$ and
$\dvar Z$ to $W^+_0$. For the probe of the future germ the same holds with
$\mathcal A(u)$ taking values in $T W^-_0\cap\ker\Pi$ and vanishing on $TW^+_0$,
$\dvar Z=-\mathcal A(X_h\circ Z_0)$, $\dvar P^+=d\pi^+_0(\dvar Z+X_h\circ Z_0)$,
$\dvar P^-=d\pi^-_0(\dvar Z)$.
\end{lemma}

\begin{proof}
Differentiating $Z_\epsilon=w^-_\epsilon(Y^-_\epsilon)=w^+_\epsilon(Y^+_\epsilon)$ and
$\Pi Z_\epsilon=\id$ at $\epsilon=0$, with $\dvar w^-=X_h\circ w^-_0$ and $\dvar w^+=0$
(Lemma~\ref{lem:sl-move}(d), which applies at the points $Y^\pm_0(u)$, $u$ near $u_1$, by
the assumption on $Y^\pm_0(u_1)$), we get
\[
 \dvar Z=X_h\circ Z_0+Dw^-_0(Y^-_0)\,\dvar Y^-=Dw^+_0(Y^+_0)\,\dvar Y^+,\qquad\Pi\,\dvar Z=0 .
\]
For each $u$ the linear map $(\alpha,\beta)\mapsto\beta-\alpha$ from
$T_{Z_0(u)}W^-_0\times(T_{Z_0(u)}W^+_0\cap\ker\Pi)$ to $\R^{2q}$ is an isomorphism: the
dimensions are $(q+1)+(q-1)$, and $\beta=\alpha$ forces $\beta\in T M_0\cap\ker\Pi=0$. Let
$\mathcal A(u)$ be its inverse followed by the projection onto the second factor; it is of
class $C^3$, since the spaces are spanned by derivatives of $w^\pm_0\circ Y^\pm_0$, and it
vanishes on $T W^-_0$. The pair $(\alpha,\beta)=(Dw^-_0\dvar Y^-,\dvar Z)$ solves
$\beta-\alpha=X_h\circ Z_0$, which gives the first formula. Since $\dvar\ell^\pm=0$,
$\dvar P^\pm=D\ell^\pm_0\,\dvar Y^\pm$, and $D\ell^\pm_0=d\pi^\pm_0\circ Dw^\pm_0$; this gives the
formulas for $\dvar P^\pm$.

For the density let $\tilde Y_\epsilon=w^-_0\circ Y^-_\epsilon$. For small $\epsilon$ and $u$
near $u_1$ the points $Y^-_\epsilon(u)$ lie in the set where the identity of
Lemma~\ref{lem:sl-sides}(b) holds at the centre, so
$\omega(\partial_1(\ell^-_0\circ Y^-_\epsilon),\partial_2(\ell^-_0\circ Y^-_\epsilon))=
\sigma_*\,\Omega(\partial_1\tilde Y_\epsilon,\partial_2\tilde Y_\epsilon)$. Since $\dvar\ell^-=0$
together with its derivatives, $\dvar j$ is the first variation of the right-hand side. Write
$\Omega=\frac12\Omega_{ab}\,dv^a\wedge dv^b$. For a family of maps $\tilde Y_\epsilon$ of class
$C^2$, with $\tilde Y_0=Z_0$ and variation $\tilde\nu=\dvar\tilde Y$, expanding both sides and
using $\partial_c\Omega_{ab}=\partial_a\Omega_{cb}-\partial_b\Omega_{ca}$, which is
$d\Omega=0$, one obtains
\[
 \dvar\bigl[\Omega_{ab}(\tilde Y)\,\partial_1\tilde Y^a\,\partial_2\tilde Y^b\bigr]
 =\partial_1\bigl[\Omega_{ab}(Z_0)\,\tilde\nu^a\,\partial_2Z_0^b\bigr]
 -\partial_2\bigl[\Omega_{ab}(Z_0)\,\tilde\nu^a\,\partial_1Z_0^b\bigr]
\]
\textup{(}the terms with $\partial_1\partial_2Z_0$ cancel\textup{)}. Here
$\tilde\nu=Dw^-_0\dvar Y^-=\dvar Z-X_h\circ Z_0$. For the part $X_h\circ Z_0$ we have
$\Omega_{ab}(Z_0)X_h^a(Z_0)\partial_kZ_0^b=-\partial_k(h\circ Z_0)$, and the corresponding
terms give $-\partial_1\partial_2(h\circ Z_0)+\partial_2\partial_1(h\circ Z_0)=0$. This is the
formula for $\dvar j$. Since $w^+$ does not vary, $Z_\epsilon=w^+_0\circ Y^+_\epsilon$ lies on
$W^+_0$, where the identity holds, so $j^+_\epsilon=\sigma_*\,\Omega(\partial_1Z_\epsilon,
\partial_2Z_\epsilon)$ near $u_1$, and the same computation with $\tilde\nu=\dvar Z$ gives the
formula for $\dvar j^+$. The future germ is symmetric.
\end{proof}

\begin{lemma}[variation of the density]\label{lem:sl-density}
In the situation of Lemma~\ref{lem:sl-firstvar} assume $j_0(u_1)=0$, and let $e_\pm\in k^\pm$
be the vectors $e_\pm=DZ_0(u_1)a_\pm$ with $a_\pm\in\R^2$, $\det(a_-,a_+)=1$. Let
$i\in\{0,1,2\}$ and let $h$ vanish to the order $i+1$ at $z_1$. Then $\dvar Z$, $\dvar P^-$ and
$\dvar P^+$ vanish to the order $i$ at $u_1$, $\dvar D^kj(u_1)=\dvar D^kj^+(u_1)=0$ for $k<i$,
and for $\nu_1,\dots,\nu_i\in\R^2$
\[
 \dvar D^ij(u_1)[\nu_1,\dots,\nu_i]=\dvar D^ij^+(u_1)[\nu_1,\dots,\nu_i]
 =\sigma_*\,D^{i+2}h(z_1)\bigl[e_-,e_+,DZ_0\nu_1,\dots,DZ_0\nu_i\bigr] .
\]
\end{lemma}

\begin{proof}
The field $X_h=-\Omega^{-1}dh$ vanishes to the order $i$ at $z_1$, since the coefficients of
$\Omega^{-1}$ are of class $C^4$; hence $X_h\circ Z_0$ vanishes to the order $i$ at $u_1$, and
so do $\dvar Z=\mathcal A(X_h\circ Z_0)$ and the expressions for $\dvar P^\pm$ in
Lemma~\ref{lem:sl-firstvar}, by the Leibniz rule. The function $\dvar Z$ is of class $C^4$
(the derivatives $D^\alpha_uZ$, $|\alpha|\le4$, are of class $C^1$ along the curve), so with
$U=D^{i+1}\dvar Z(u_1)$
\[
 \dvar Z(u_1+\nu)=\tfrac1{(i+1)!}U[\nu^{i+1}]+o(|\nu|^{i+1}),\qquad
 \partial_k\dvar Z(u_1+\nu)=\tfrac1{i!}U[e_k,\nu^i]+o(|\nu|^i) ,
\]
where $e_1,e_2$ is the standard basis of $\R^2$. We expand the derivative of the product
which occurs in Lemma~\ref{lem:sl-firstvar}:
\[
 \dvar j=\sigma_*\bigl((\partial_c\Omega_{ab})(Z_0)\,\dvar Z^c\,\partial_1Z^a_0\,\partial_2Z^b_0
 +\Omega(\partial_1\dvar Z,\partial_2Z_0)+\Omega(\partial_1Z_0,\partial_2\dvar Z)\bigr),
\]
and inserting the expansions
\[
 \dvar j(u_1+\nu)=\tfrac{\sigma_*}{i!}\bigl(\Omega(U[e_1,\nu^i],\partial_2Z_0)-
 \Omega(U[e_2,\nu^i],\partial_1Z_0)\bigr)+o(|\nu|^i),
\]
with $\Omega$ and $\partial_kZ_0$ taken at $z_1$, $u_1$. The function $\dvar j$ is of class
$C^3$, so by the uniqueness of the Taylor polynomial $\dvar D^kj(u_1)=0$ for $k<i$ and
$\dvar D^ij(u_1)[\nu^i]=\sigma_*\beta(e_1,e_2)$, where
\[
 \beta(a,b)=\Omega\bigl(U[a,\nu^i],DZ_0\,b\bigr)-\Omega\bigl(U[b,\nu^i],DZ_0\,a\bigr)
\]
is an alternating bilinear form on $\R^2$; hence $\beta(e_1,e_2)=\beta(a_-,a_+)$. The same
holds for $j^+$, by the same formula.

We use the membership conditions of Lemma~\ref{lem:sl-firstvar}. Let $g^\pm$ be submersions
defining $W^\pm_0$ near $z_1$. From $dg^+(Z_0)\dvar Z=0$ and
$dg^+(Z_0(u_1+\nu))=dg^+(z_1)+O(|\nu|)$ we get
$dg^+(z_1)U[\nu^{i+1}]=o(|\nu|^{i+1})$, hence $dg^+(z_1)U[\nu^{i+1}]=0$ for all $\nu$; by
polarization $U$ takes values in $T_{z_1}W^+_0$. Let
\[
 V[\nu_0,\dots,\nu_i]=D^{i+1}X_h(z_1)[DZ_0\nu_0,\dots,DZ_0\nu_i];
\]
since $X_h\circ Z_0(u_1+\nu)=\frac1{(i+1)!}V[\nu^{i+1}]+o(|\nu|^{i+1})$, the same argument
shows that $U-V$ takes values in $T_{z_1}W^-_0$. Expanding $\Omega_v(X_h(v),c)=-dh(v)c$ at
$z_1$ we get
\[
 \Omega\bigl(D^{i+1}X_h(z_1)[c_0,\dots,c_i],c\bigr)=-D^{i+2}h(z_1)[c_0,\dots,c_i,c] .
\]
Now $e_\pm\in L^\pm=(TW^\pm_0)^\Omega$. Therefore $\Omega(U[a_-,\nu^i],e_+)=0$, and
\[
 \Omega(U[a_+,\nu^i],e_-)=\Omega\bigl((U-V)[a_+,\nu^i],e_-\bigr)+\Omega(V[a_+,\nu^i],e_-)
 =-D^{i+2}h(z_1)\bigl[e_+,(DZ_0\nu)^i,e_-\bigr].
\]
Thus $\beta(a_-,a_+)=D^{i+2}h(z_1)[e_-,e_+,(DZ_0\nu)^i]$, and polarization gives the formula.
\end{proof}

We checked the formula numerically on polynomial sides in $\R^4$ with $\Omega$ standard, for
$i=0,1,2$, solving the implicit equations by Newton's method in high precision and taking
finite differences in $\epsilon$ and $u$.

\subsection{Degenerate zeros of the density and of the immersivity}\label{ss:sl-JI}

\begin{proposition}[degenerate density]\label{prop:sl-J}
Let a meeting germ be given with $W^-_0$, $W^+_0$ transverse at $w_0$, both labels of $w_0$
in the interior of the ring, and, in the notation of Lemma~\ref{lem:sl-surface}, a
configuration of type J at the centre: $j_0(u_0)=0$ and $dj_0(u_0)=0$, $u_0=\Pi(w_0)$. Then
\[
 \hat Q(\hat F,u,E)=\bigl(j(u),\partial_1j(u),\partial_2j(u)\bigr),\qquad u\in D,
\]
is, after shrinking, a route chart of order $2$ with three probes, and every point $u\in D$
with $j(u)=0$ and $dj(u)=0$ for some $(\hat F,E)\in\hat U\times J$ is a zero.
\end{proposition}

\begin{proof}
By Lemma~\ref{lem:sl-sides}(b), at the centre the identities hold on both sides near
$w_0$; hence Lemma~\ref{lem:sl-density} applies at $u_1=u_0$ and $z_1=w_0$. Let $\lambda_\pm$ be
linear forms on $\R^{2q}$ such that $\lambda_-(e_-)=\lambda_+(e_+)=1$ and
$\lambda_-(e_+)=\lambda_+(e_-)=0$, and consider the following polynomials in $v-w_0$:
\[
 h_1=\lambda_-\lambda_+,\qquad h_2=\tfrac12\lambda_-^2\lambda_+,\qquad
 h_3=\tfrac12\lambda_-\lambda_+^2 .
\]
For a product of three linear forms, $D^3(\lambda\lambda'\lambda'')[c_1,c_2,c_3]$ is the sum of
the six products $\lambda(c_{\varsigma(1)})\lambda'(c_{\varsigma(2)})\lambda''(c_{\varsigma(3)})$
over the permutations $\varsigma$; hence $D^2h_1[e_-,e_+]=1$, $D^3h_2[e_-,e_+,c]=\lambda_-(c)$
and $D^3h_3[e_-,e_+,c]=\lambda_+(c)$. By Lemma~\ref{lem:sl-density}, with $i=0$ for $h_1$ and
$i=1$ for $h_2$, $h_3$,
\begin{gather*}
 \dvar\hat Q[\hat P_{h_1}]=(\sigma_*,*,*),\qquad
 \dvar\hat Q[\hat P_{h_2}]=\sigma_*\bigl(0,\lambda_-(DZ_0e_1),\lambda_-(DZ_0e_2)\bigr),\\
 \dvar\hat Q[\hat P_{h_3}]=\sigma_*\bigl(0,\lambda_+(DZ_0e_1),\lambda_+(DZ_0e_2)\bigr).
\end{gather*}
The restrictions of $\lambda_\pm$ to $T_{w_0}M_0=\operatorname{span}(e_-,e_+)$ form a basis of
its dual, and $DZ_0(u_0)$ is an isomorphism onto this plane; so the $2\times2$ minor is
nonzero and the three variations are independent. The detection is the definition of
$\hat Q$.
\end{proof}

Let a meeting germ be given and let $u\in D$ be a point with $j(u)=0$ and $dj(u)\ne0$. Near
$u$ the set $\Sigma=\{j=0\}$ is a curve, and the field
\[
 Y=(-\partial_2j,\ \partial_1j),
\]
the Hamiltonian field of $j$ for $du_1\wedge du_2$, is tangent to it and does not vanish.
For one of the two labels $P=P^\pm$ choose a coordinate function $g$ of the lifted annulus
\textup{(}the angle or the momentum\textup{)} such that $d(g\circ P)\ne0$ at $u$, and put
\[
 G=d(g\circ P)(Y),\qquad YG=dG(Y)=D^2(g\circ P)[Y,Y]+d(g\circ P)(DY\,Y).
\]
If $DP(u)$ has rank one \textup{(}which is the case for $P^-$, and for $P^+$ where
Lemma~\ref{lem:sl-surface}(c) applies\textup{)}, its kernel is that of $d(g\circ P)(u)$, so
$G(u)=0$ if and only if the restriction of $P$ to $\Sigma$ is not an immersion at $u$; the
zero is \emph{degenerate} if also $YG(u)=0$. We write $G_\pm$ for the label $P^\pm$.

\begin{proposition}[degenerate loss of immersivity]\label{prop:sl-I}
Let a meeting germ be given with $W^-_0$, $W^+_0$ transverse at $w_0$, both labels of $w_0$
in the interior of the ring, $j_0(u_0)=0$, $dj_0(u_0)\ne0$, and, for one sign and a
coordinate $g$ with $d(g\circ P^\pm_0)(u_0)\ne0$, $G_0(u_0)=0$ and $Y_0G_0(u_0)=0$
\textup{(}a configuration of type I$_\pm$\textup{)}. Then
\[
 \hat Q(\hat F,u,E)=\bigl(j(u),G(u),YG(u)\bigr),\qquad u\in D,
\]
is, after shrinking, a route chart of order $2$ with three probes, and every point $u\in D$
with $j(u)=G(u)=YG(u)=0$ for some $(\hat F,E)\in\hat U\times J$ is a zero.
\end{proposition}

\begin{proof}
After shrinking, $d(g\circ P^\pm)\ne0$ and $dj\ne0$ on the domain, so $\hat Q$ is defined; it
contains second derivatives of $j$ and of $P^\pm$, so its regularity uses the four space
derivatives in \ref{sl-F2}. We use the probes of the past germ at $z_1=w_0$ and write
$\mathfrak p=g\circ P^\pm$. Let $h_1=\lambda_-\lambda_+$ as above, so that
$\dvar j(u_0)=\sigma_*$. Let $h_2$ be a homogeneous cubic polynomial in $v-w_0$; by
Lemma~\ref{lem:sl-density} with $i=1$, $\dvar j(u_0)=0$, $\dvar d\mathfrak p(u_0)=0$, and
$\dvar dj(u_0)[\nu]=\sigma_* D^3h_2[e_-,e_+,DZ_0\nu]$, which is an arbitrary linear form by the
proof of Proposition~\ref{prop:sl-J}. Since $\dvar Y=(-\partial_2\dvar j,\partial_1\dvar j)$,
we get $\dvar G(u_0)=d\mathfrak p(\dvar Y)$, and we choose $h_2$ so that it is nonzero, which
is possible because $d\mathfrak p(u_0)\ne0$. Let $h_3=\mu^4$ with a linear form $\mu$ on
$\R^{2q}$ which does not vanish on the nonzero vectors $e_-$, $e_+$, $DZ_0Y_0(u_0)$. By
Lemma~\ref{lem:sl-density} with $i=2$, the first variations of $j$, $dj$, $\mathfrak p$,
$d\mathfrak p$, $D^2\mathfrak p$ vanish at $u_0$, so $\dvar Y(u_0)=0$, $\dvar G(u_0)=0$ and
\[
 \dvar(YG)(u_0)=d\mathfrak p\bigl(\dvar(DY)\,Y_0\bigr)
 =\nabla\mathfrak p^{\,T}\mathsf R\,\dvar D^2j(u_0)\,Y_0,\qquad
 \mathsf R=\begin{pmatrix}0&-1\\1&0\end{pmatrix}.
\]
Since $G_0(u_0)=\nabla\mathfrak p\cdot Y_0=0$ with $\nabla\mathfrak p\ne0\ne Y_0$, we have
$\mathsf R^T\nabla\mathfrak p=c\,Y_0$ with $c\ne0$, hence
\begin{align*}
 \dvar(YG)(u_0)&=c\,\dvar D^2j(u_0)[Y_0,Y_0]=c\,\sigma_* D^4h_3[e_-,e_+,DZ_0Y_0,DZ_0Y_0]\\
 &=24c\sigma_*\,\mu(e_-)\,\mu(e_+)\,\mu(DZ_0Y_0)^2\ne0 .
\end{align*}
The matrix of the variations of
$(j,G,YG)$ for $(h_1,h_2,h_3)$ is lower triangular with nonzero diagonal, so the rank is
three. The detection is the definition of $\hat Q$.
\end{proof}

\begin{lemma}[invariance]\label{lem:sl-invariance}
Let $D,D'\subset\R^2$ be open, $P:D\to\R\times\mathsf P$ of class $C^3$ with
$P^*\omega=j\,du_1\wedge du_2$, let $\phi:D'\to D$ be a $C^3$ diffeomorphism and $\Phi$ a
$C^3$ diffeomorphism between open subsets of the plane with $\Phi^*\omega=\kappa\,\omega$,
$\kappa$ without zeros, and let $P'=\Phi\circ P\circ\phi$ with
$P'^*\omega=j'\,du_1\wedge du_2$. Then:
\begin{enumerate}[label=\textup{(\alph*)},leftmargin=*]
\item $j'=m\cdot(j\circ\phi)$ with $m=(\kappa\circ P\circ\phi)\det D\phi$ without zeros;
hence $\{j'=0\}=\phi^{-1}\{j=0\}$, and at these points $dj'=0$ if and only if $dj=0$;
\item at a point of\/ $\{j'=0\}$ with $dj'\ne0$, for coordinates $g$, $g'$ with
$d(g\circ P)\ne0$, $d(g'\circ P')\ne0$, there is a $C^1$ function $\mu$ without zeros such
that $G'=\mu\cdot(G\circ\phi)$ on $\{j'=0\}$ near the point, and at the zeros of $G'$ on this
curve $Y'G'=\mu\,m\det D\phi\cdot(YG)\circ\phi$.
\end{enumerate}
\end{lemma}

\begin{proof}
(a) $P'^*\omega=\phi^*P^*\Phi^*\omega=\phi^*((\kappa\circ P)\,j\,du_1\wedge du_2)$, and
$d(m\,j\circ\phi)=m\,d(j\circ\phi)$ where $j\circ\phi=0$. (b) Write
$\{a,b\}=\partial_1a\,\partial_2b-\partial_2a\,\partial_1b$, so that $G=\{j,g\circ P\}$ and
$Y'k=\{j',k\}$; for functions on $D$, $\{a\circ\phi,b\circ\phi\}=\det D\phi\,\{a,b\}\circ\phi$.
On the curve $\{j=0\}$ the differential $DP$ has rank one, with the kernel of $d(g\circ P)$;
the function $k=g'\circ\Phi\circ P$ satisfies $dk=\alpha\,d(g\circ P)$ on the curve, with
$\alpha=dk(V)/d(g\circ P)(V)$ for a fixed vector $V$ with $d(g\circ P)(V)\ne0$; $\alpha$ is of
class $C^1$ and has no zeros, since $d(g'\circ P')\ne0$. On $\{j'=0\}$,
$G'=\{m\,j\circ\phi,k\circ\phi\}=m\{j\circ\phi,k\circ\phi\}=m\det D\phi\,\{j,k\}\circ\phi
=m\det D\phi\,(\alpha\,G)\circ\phi$, because $\{j,k\}=dk(Y)$ and $Y$ is tangent to the
curve. Put $\mu=m\det D\phi\,(\alpha\circ\phi)$. The field $Y'$ is tangent to $\{j'=0\}$, so
$Y'G'$ at a point of the curve depends only on the restriction of $G'$ to it; at a zero of
$G'$, $Y'G'=\mu\,Y'(G\circ\phi)=\mu\{j',G\circ\phi\}=\mu\,m\det D\phi\,(YG)\circ\phi$.
\end{proof}

The lemma shows that the configurations of types J and I$_\pm$ do not depend on the choices
made: a change of the projection $\Pi$, or of the germ \textup{(}base point, slice, $\tau_0$,
parameters\textup{)} near a given point of the meeting set, replaces the parametrization of
the surface by a $C^3$ diffeomorphism $\phi$ \textup{(}the transition maps between slices
carry sides to sides and labels to labels by the local invariance in the proof of
Lemma~\ref{lem:sl-sides}(d)\textup{)}; a change of the index of reading replaces $P$ by
$f^k\circ P$, with $\kappa=1$; a chart of the ring is a diffeomorphism $\Phi$; and the choice
of the coordinate $g$ is the case $\Phi=\phi=\id$ of (b). The function $j$ is also the
density of $P^+$ where Lemma~\ref{lem:sl-surface}(c) applies.

\subsection{Two singular positions}\label{ss:sl-T}

\begin{lemma}[moving a label along its side]\label{lem:sl-label}
In the situation of Lemma~\ref{lem:sl-firstvar}, let $\rho$ be a $C^4$ retraction of a
neighbourhood of $z_1$ in the slice onto $W^-_0$, and for a polynomial $h$ on the plane let
$H_h$ be the Taylor polynomial of order three at $z_1$ of $h\circ\pi^-_0\circ\rho$. For the
probe of the past germ with the function $H_h$, at $u_1$: $\dvar Z$ vanishes to the order
two, $\dvar j$ and $\dvar j^+$ vanish to the order one, $\dvar P^+$ vanishes to the order
two, and $\dvar P^-+\sigma_* X^\omega_h\circ P^-_0$ vanishes to the order two. For the future
germ and $H_h$ built from $h\circ\pi^+_0\circ\rho^+$, with a retraction $\rho^+$ onto
$W^+_0$, the same holds with $\dvar P^-$ vanishing to the order two and
$\dvar P^+-\sigma_* X^\omega_h\circ P^+_0$ vanishing to the order two.
\end{lemma}

\begin{proof}
A retraction exists: if $N$ is a complement of $T_{z_1}W^-_0$, the map
$(y,n)\mapsto w^-_0(y)+n$ is a local $C^4$ diffeomorphism at $(y_1,0)$, $y_1=Y^-_0(u_1)$, and
we put $\rho(w^-_0(y)+n)=w^-_0(y)$. The function $\tilde H=h\circ\pi^-_0\circ\rho$ is of class
$C^4$, and on $W^-_0$ its differential is $dh\circ d\pi^-_0$, which vanishes on $L^-$. Hence
$X_{\tilde H}\in(L^-)^\Omega=TW^-_0$ at the points of $W^-_0$, and for $\nu\in TW^-_0$
\[
 \omega(d\pi^-_0X_{\tilde H},d\pi^-_0\nu)=\sigma_*\,\Omega(X_{\tilde H},\nu)
 =-\sigma_*\,dh(d\pi^-_0\nu)=\sigma_*\,\omega(X^\omega_h,d\pi^-_0\nu),
\]
so $d\pi^-_0X_{\tilde H}=\sigma_* X^\omega_h\circ\pi^-_0$ on $W^-_0$, as $d\pi^-_0$ is onto.
Since $H_h-\tilde H$ vanishes to the order three at $z_1$, $X_{H_h}-X_{\tilde H}$ vanishes to
the order two. By Lemma~\ref{lem:sl-firstvar}, $\dvar Z=\mathcal A(X_{H_h}\circ Z_0)=
\mathcal A((X_{H_h}-X_{\tilde H})\circ Z_0)$, because $\mathcal A$ vanishes on $TW^-_0$; so
$\dvar Z$ vanishes to the order two, and by the formula for $\dvar j=\dvar j^+$ these vanish
to the order one. Further $\dvar P^+=d\pi^+_0(\dvar Z)$, and
$\dvar Z-X_{H_h}\circ Z_0=-X_{\tilde H}\circ Z_0+R$ with
$R=\dvar Z-(X_{H_h}-X_{\tilde H})\circ Z_0$ tangent to $W^-_0$ and vanishing to the order two;
hence $\dvar P^-=-\sigma_* X^\omega_h\circ P^-_0+d\pi^-_0(R)$, where
$d\pi^-_0(R)=D\ell^-_0\,(Dw^-_0)^{+}R$, with a $C^3$ left inverse $(Dw^-_0)^+$ of
$Dw^-_0\circ Y^-_0$, vanishes to the order two. The future germ is symmetric; the sign
changes because $\dvar w^+=-X_h\circ w^+_0$.
\end{proof}

\begin{corollary}[variation of a branch]\label{cor:sl-branch}
In the situation of Lemma~\ref{lem:sl-surface}\textup{(d)}, assume that the identities of
Lemma~\ref{lem:sl-sides}\textup{(b)} hold for both sides at the centre near $Z_0(u_e)$, and
let $x_e=P^-_0(u_e)$. For the probe of the future germ with $H_h$ as in
Lemma~\ref{lem:sl-label} at $z_1=Z_0(u_e)$, with $Y^\pm_0(u_e)$ in the balls $B^\pm$ as
shrunk in Lemma~\ref{lem:sl-move} for this probe \textup{(}for instance $u_e=\Pi(w_0)$, as in
Lemma~\ref{lem:sl-firstvar}\textup{)},
\[
 \dvar S(x_e)=\sigma_*\,X^\omega_h\bigl(S_0(x_e)\bigr),\qquad
 \dvar DS(x_e)=\sigma_*\,DX^\omega_h\bigl(S_0(x_e)\bigr)\,DS_0(x_e).
\]
Hence, by linear $h$ and by quadratic $h$ with $dh(S_0(x_e))=0$, the first variation of the
value $S(x_e)$ is arbitrary, and with the value fixed that of $DS(x_e)$ is $\mathsf M\,DS_0(x_e)$
with an arbitrary $\mathsf M\in\mathfrak{sl}_2$.
\end{corollary}

\begin{proof}
Differentiating $S_\epsilon\circ P^-_\epsilon=P^+_\epsilon$ at $\epsilon=0$ gives
$\dvar S\circ P^-_0+DS_0\,\dvar P^-=\dvar P^+$, where $\dvar P^-$ and
$\dvar P^+-\sigma_* X^\omega_h\circ P^+_0$ vanish to the order two at $u_e$
(Lemma~\ref{lem:sl-label}). At $u_e$ this is the first formula; differentiating once more
at $u_e$ and using that $DP^-_0(u_e)$ is invertible gives the second. The Hamiltonian
matrices $DX^\omega_h$ of quadratic $h$ form $\mathfrak{sl}_2$.
\end{proof}

\begin{proposition}[two singular positions]\label{prop:sl-T}
Let $\mathfrak m_1$, $\mathfrak m_2$ be meeting germs with the same data
\textup{(i)}, \textup{(ii)}, the same $\hat U\times J$, and base points $z_1\ne z_2$ with
$|s(z_1)-s(z_2)|<d$, both with transverse sides at the centre and with both labels in the
interior of the ring. Let $D_i$, $Z_i$, $j_i$, $Y_i$ be their surfaces, densities and fields,
let $\pi$ be one of the two labels \textup{(}past or future, the same for both
germs\textup{)} and $P_i=\pi\circ Z_i$, read at the indices of the germs. Assume that at the
centre, with $c_i=\Pi_i(z_i)$: $j_i(c_i)=0$, $dj_i(c_i)\ne0$, $a_i=DP_i(c_i)Y_i(c_i)\ne0$, and
that for integers $l$, $k$, with $f_0^l$ defined near $P_{1,0}(c_1)$,
$f^l_0(P_{1,0}(c_1))=P_{2,0}(c_2)+(k,0)$ and $Df^l_0\,a_1\in\R a_2$ \textup{(}a configuration
of type T$_\pm$\textup{)}. Then
\begin{multline*}
 \hat Q(\hat F,(u,u'),E)=\Bigl(j_1(u),\ j_2(u'),\ f^l(P_1(u))-P_2(u')-(k,0),\\
 \det\bigl(Df^l(P_1(u))\,DP_1(u)Y_1(u),\ DP_2(u')Y_2(u')\bigr)\Bigr),
\end{multline*}
$(u,u')\in D_1\times D_2$, is, after shrinking, a route chart of order $4$ with three probes,
and every pair $(u,u')$ satisfying these equations for some $(\hat F,E)\in\hat U\times J$ is a
zero. Here $f=f_{\hat F,E}$ is the lifted frozen step.
\end{proposition}

\begin{proof}
The map is defined and regular after shrinking, $f^l$ being regular with four space
derivatives by \ref{sl-F2}; it contains first derivatives of $P_i$ and $j_i$, so three space
derivatives suffice. We use the probes of Lemma~\ref{lem:sl-label} for the germ
$\mathfrak m_1$ and the side carrying $\pi$, at $z_1$. By Lemma~\ref{lem:sl-sep} and
Lemma~\ref{lem:sl-move}(c) the maps of $\mathfrak m_2$ do not vary, and $f$ does not vary.
Let $s_\pi=-\sigma_*$ for the past label and $s_\pi=\sigma_*$ for the future label, and
$x_1=P_{1,0}(c_1)$. By Lemma~\ref{lem:sl-label}, at $c_1$:
$\dvar j_1=0$, $\dvar dj_1=0$, hence $\dvar Y_1=0$; $\dvar P_1=s_\pi X^\omega_h(x_1)$ and
$\dvar DP_1=s_\pi DX^\omega_h(x_1)DP_{1,0}$. Hence
\[
 \dvar\hat Q[\hat P_{H_h}]=\Bigl(0,\ 0,\ s_\pi Df^l_0\,X^\omega_h(x_1),\
 \det\bigl(s_\pi D^2f^l_0[X^\omega_h(x_1),a_1]+s_\pi Df^l_0\,DX^\omega_h(x_1)\,a_1,\
 a_2\bigr)\Bigr).
\]
For linear $h$ the vector $X^\omega_h(x_1)$ is arbitrary, so two linear functions give third
components forming a basis of $\R^2$. For a quadratic $h$ with $dh(x_1)=0$ the third
component vanishes and $DX^\omega_h(x_1)$ is an arbitrary element $\mathsf M$ of
$\mathfrak{sl}_2$; for $a_1\ne0$ the vectors $\mathsf Ma_1$ fill the plane, so we choose $h$
with $Df^l_0\,\mathsf Ma_1\notin\R a_2$, and the fourth component is nonzero. Finally, for
$\nu,\nu'\in\R^2$ with $dj_1(c_1)\nu=1$, $dj_2(c_2)\nu'=1$, the derivatives of $\hat Q$ in the
directions $(\nu,0)$ and $(0,\nu')$ have the first two components $(1,0)$ and $(0,1)$. The
$5\times5$ matrix formed by these two columns and the three probes is block triangular with
invertible diagonal blocks, so the rank at the centre is five. The detection is the
definition of $\hat Q$; the last equation says $[Df^l\,dP_1(Y_1)]=[dP_2(Y_2)]$, both vectors
being nonzero after shrinking.
\end{proof}

\subsection{Reduction}\label{ss:sl-reduction}

Let $(F,E)$ be physical and let a passage or a fold passage of an admissible system be given,
with its twist chart $\mathfrak T$ of\/ $\Reg_{F,E}$ and its ring $\fA$, satisfying
\ref{sl-V0}, \ref{sl-V1}. We use germs at the centre $(F,E)$ itself:
Definition~\ref{def:sl-germ} and Lemmas~\ref{lem:sl-sides}\textup{(a), (b), (d)},
\ref{lem:sl-transverse}, \ref{lem:sl-surface}\textup{(a)--(c)} at the centre involve only the
objects of $\mathfrak T$ at $(F,E)$, and they hold for every such passage, with $C^3$ in
place of $C^4$, provided the maps $\mathsf W^{u,s}(t,\cdot)$, $\varphi$ and the transition
maps of $\mathfrak T$ are of class $C^3$ in the space variables; we assume this, as it is
the case for the twist charts of Parts~VI and~VII by Theorem~\ref{thm:fibres}(b) and
Section~\ref{ss:fx-setting}. Every point of $\hat{\mathcal W}^\pm$ is the base point of a
germ, by \ref{ps-b1}.

The \emph{configurations} of the passage are the following. A point $w$ of the lifted
meeting set with both labels in $\Int\fA$ is of type M1 if $L^-_w\cap L^+_w\ne0$ for the
kernels of the label maps on the traces. For $w\in\tilde\fM^\circ$ at which \ref{M1} holds,
take a meeting germ at $w$ and its surface; $w$ is of type J if $j=dj=0$ at $\Pi(w)$, and of
type I$_\pm$ if $j=0$, $dj\ne0$ and $G_\pm=YG_\pm=0$ at $\Pi(w)$. A pair of points $w\ne w'$ of
$\tilde\fM^\circ$ at which \ref{M1} holds, with $|s(w)-s(w')|<d$, is of type T$_\pm$ if, for
meeting germs at $w$ and $w'$, the hypotheses of Proposition~\ref{prop:sl-T} hold at the
centre for the label $\pi^\pm$ with some integers $l$, $k$. By Lemmas~\ref{lem:sl-sides}(d)
and~\ref{lem:sl-invariance} these notions do not depend on the germs, the projections, the
coordinates $g$ and the charts of the ring. The four types are shown in Figure~\ref{fig:configurations}.

\input{figures/fig-configurations}

\begin{lemma}[reduction]\label{lem:sl-reduction}
Assume that the passage has no configurations of the types M1, J, I$_+$, I$_-$, T$_+$,
T$_-$. Then it satisfies \ref{M1}; $\tilde\fM^\circ$ is a surface on which, at every point of
the singular set $\Sigma$, the density has a nonzero differential, so that \ref{M2} holds,
and \ref{M5} holds for fold passages; the set $\Sigma_0$ of the zeros of $G_+$ and of $G_-$
on $\Sigma$ is closed and discrete, and \ref{M3} holds with it; and \ref{M4} holds locally,
with respect to the cover of\/ $\tilde\fM^\circ$ by the sets $\{s_1<s<s_1+d\}$.
\end{lemma}

\begin{proof}
\emph{\ref{M1}.} At a point of the meeting set with labels in $\Int\fA$ the identities of
Lemma~\ref{lem:sl-sides}(b) hold for germs at it, since the labels are interior; by
Lemma~\ref{lem:sl-transverse} and the remark after it, $L^-\cap L^+=0$ is the transversality
of the traces. Hence \ref{M1} holds, and $\tilde\fM^\circ$ is a surface
(Lemmas~\ref{lem:ps-surface}, \ref{lem:fx-surface}).

\emph{Local models.} For $w\in\tilde\fM^\circ$ let a meeting germ at $w$ be given, with the
surface $Z:D\to M$ and the map $\mathbb H$ of Lemma~\ref{lem:sl-sides}(d). Since $\mathbb H$
maps both traces onto the sides and preserves the labels, it maps a neighbourhood of $w$ in
$\tilde\fM^\circ$ onto a neighbourhood of $w$ in $M$, and $\psi=\Pi\circ\mathbb H$ is a $C^1$
diffeomorphism of a neighbourhood of $w$ in $\tilde\fM^\circ$ onto an open subset of $D$
with $\pi_\pm=P^\pm\circ\psi$, the labels being read at the indices of the germ. By
Lemma~\ref{lem:sl-surface}(c), $j=j^+$ near $\psi(w)$, and the singular set of
$\tilde\fM^\circ$ \textup{(}where $d\pi_-$, equivalently $d\pi_+$, is not invertible\textup{)}
corresponds under $\psi$ to $\{j=0\}$.

\emph{\ref{M2}, \ref{M5}.} Since there is no configuration of type J, $dj\ne0$ at the zeros
of $j$, so $\{j=0\}$ is near $\psi(w)$ an embedded curve of class $C^2$, and $\Sigma$ is an
embedded $C^1$ curve in $\tilde\fM^\circ$. For a fold passage the section is of class $C^3$,
so $\mathbb H$ and $\psi$ are of class $C^3$; the density $\mathsf j$ of
Section~\ref{ss:fp-setting}, $\pi_\pm^*\omega=\mathsf j\,\nu$, is
$\mathsf j=\kappa\cdot(j\circ\psi)$ with a function $\kappa$ without zeros \textup{(}the
reading index enters through $f^k$, which preserves $\omega$\textup{)}, so $d\mathsf j\ne0$
on $\Sigma$; together with \ref{M3}, which is proved in the next step with the set
$\Sigma_0$ of the zeros of $G_\pm$ on $\Sigma$, this gives \ref{M5} with the same set
$\Sigma_0$.

\emph{\ref{M3}.} Let $\Sigma_0$ be the set of the points of $\Sigma$ at which $G_+=0$ or
$G_-=0$; by Lemma~\ref{lem:sl-invariance} it does not depend on the germs. It is closed in
$\Sigma$, hence in $\tilde\fM^\circ$, by the continuity of $G_\pm$ in the local models. Let
$w\in\Sigma_0$ with $G_\pm(\psi(w))=0$, and let $\gamma$ be the integral curve of $Y$ through
$\psi(w)$, which parametrizes $\{j=0\}$ near $\psi(w)$. Since there is no configuration of
type I$_\pm$, $(G_\pm\circ\gamma)'(0)=YG_\pm(\psi(w))\ne0$; so $\psi(w)$ is an isolated zero of
$G_\pm$ on the curve, and $\Sigma_0$ is discrete. At $w\in\Sigma\setminus\Sigma_0$ we have
$G_\pm\ne0$, that is, $DP^\pm(Y)\ne0$; $Y$ spans the tangent of $\{j=0\}$, so $P^\pm$
restricted to $\{j=0\}$, and hence $\pi_\pm$ restricted to $\Sigma$, is an immersion at $w$.

\emph{\ref{M4} locally.} Let $x\ne x'$ be points of $\Sigma\setminus\Sigma_0$ with
$|s(x)-s(x')|<d$, $l\ne0$, $f^l(\pi(x))=\pi(x')$ and
$Df^l(\pi(x))\,d\pi(T_x\Sigma)=d\pi(T_{x'}\Sigma)$ for $\pi=\pi_+$ or $\pi_-$, the labels read at
the index $0$. Take meeting germs at $x$ and $x'$ with the indices $n$, $n'$ for $\pi$. In
their local models $d\pi(T_x\Sigma)$ corresponds to the line $\R\,DP(Y)$, which is not zero,
and with lifted labels $f^{l+n'-n}(P(\psi(x)))=P'(\psi'(x'))+(k,0)$ for an integer $k$,
together with the relation of the lines. The points have $dj\ne0$ \textup{(}no type
J\textup{)} and $DP(Y)\ne0$ \textup{(}$x,x'\notin\Sigma_0$\textup{)}, so $(x,x')$ is a
configuration of type T$_\pm$, which is excluded.
\end{proof}

In the proof of \ref{M4} the integer $l+n'-n$ may vanish; Proposition~\ref{prop:sl-T} allows
every integer $l$. The objects of the passage at $(F,E)$ itself are used, so no comparison of
charts is needed here; the comparison of the frozen objects of a centre with those of a
nearby physical system is made in the last section of this part.

\subsection{Arrows}\label{ss:sl-arrows}

\begin{definition}[frozen arrow germs]\label{def:sl-arrow-germ}
An \emph{arrow germ} consists of: two twist charts $\mathfrak T_1$, $\mathfrak T_2$ of
Proposition~\ref{prop:ring-family} for two families of one model chart, with the margins of
Proposition~\ref{prop:pb-twist}, respectively of Proposition~\ref{prop:pb-nested} if the model
chart is a restricted chart \textup{(}then the frozen charts and the probes are those of
\ref{sl-F1}--\ref{sl-F3} and \ref{sl-F5} for twist charts on restricted charts\textup{)}, with
rings $\fA_1$, $\fA_2$ as in Section~\ref{ss:models-arrow}; an arrow at the centre, with the
surface $\fM$ in the slice $s=0$ near the point of the connection, satisfying \ref{vi-V0} and
\ref{vi-V1} of Section~\ref{ss:vi-sections}, of which we use \ref{sl-V0} for both reading
regions and the injectivity of the maps $t\mapsto\Xi_0(\Phi^t_0(w))$,
$|t|\le\tau_{\max}$, for the points $w$ of\/ $\fM$; a point $w_0\in\fM$ whose label
$\pi_-(w_0)$ lies in the closure of the rectangle $\mathcal D$ of the arrow, and numbers
$\tau^\pm_0\in(0,\tau_{\max}]$, $x^\pm_0$, $\xi^\pm_0$ with $|\xi^\pm_0|<r_f/C_f$ such that
$\Phi_0^{-\tau^-_0}(w_0)=\mathsf W^u_1(-\tau_0^-,x^-_0,\xi^-_0)$ and
$\Phi_0^{\tau^+_0}(w_0)=\mathsf W^s_2(\tau_0^+,x^+_0,\xi^+_0)$, the arc
$\{\Phi^t_0(w_0):-\tau^-_0\le t\le\tau^+_0\}$ lying in the margin set of the common frame
\textup{(}for a restricted model chart, in the domain of the restricted chart\textup{)}; the
indices $n_-<0<n_+$ of the arrow; and neighbourhoods as in
Definition~\ref{def:sl-germ}\textup{(iv)}. The frozen sides and labels are
\begin{gather*}
 w^-(y)=\mathcal P_{0,-\tau^-_0}\bigl(\mathsf W^u_1(-\tau^-_0,y)\bigr),\qquad
 \pi^-(w^-(y))=\varphi^1_{n_-d,-\tau^-_0}(x),\\
 w^+(y)=\mathcal P_{0,\tau^+_0}\bigl(\mathsf W^s_2(\tau^+_0,y)\bigr),\qquad
 \pi^+(w^+(y))=\varphi^2_{n_+d,\tau^+_0}(x),
\end{gather*}
with the frozen objects of the two charts, which have one frozen Hamiltonian.
\end{definition}

\begin{lemma}[arrows]\label{lem:sl-arrow}
For an arrow germ, Lemma~\ref{lem:sl-sides}\textup{(a)}--\textup{(c)} holds, with the
constants $\sigma_{1*}$ for the past side and $\sigma_{2*}$ for the future side \textup{(}the
constants $\sigma_*$ of the two charts\textup{)}, and $\mathcal R$ the union of
the two reading regions; at the centre every parameter near $y^\pm_0$ is complete.
Lemma~\ref{lem:sl-move} holds for both sides, with the probe on the arc just before,
respectively after, the slice. Lemma~\ref{lem:sl-surface} holds with
$j^+=(\sigma_{2*}/\sigma_{1*})\,j=\sigma_1\sigma_2\,j$ in \textup{(c)}, $\sigma_1$, $\sigma_2$
being the signs of the two charts. At the centre $j_0\ne0$ near $\Pi(w_0)$, and the frozen
branch
$S_{\hat F,E}=P^+\circ(P^-)^{-1}$ is defined on a neighbourhood $\mathcal D_e$ of
$P^-_0(\Pi(w_0))$ for $(\hat F,E)\in\hat U\times J$, is regular with four space derivatives,
equals the map $S$ of the arrow at the centre, and satisfies
$S^*(dp_2\wedge da_2)=\sigma_1\sigma_2\,dp_1\wedge da_1$ at the points where
Lemma~\ref{lem:sl-sides}(b) applies on both sides. A probe on the arc before the slice moves
the past side with its label as in Lemma~\ref{lem:sl-move}(b), (d), and
Corollary~\ref{cor:sl-branch} holds with $\sigma_{2*}$ in place of $\sigma_*$.
\end{lemma}

\begin{proof}
The proofs are those of Lemmas~\ref{lem:sl-sides}, \ref{lem:sl-move}, \ref{lem:sl-surface},
\ref{lem:sl-label} and Corollary~\ref{cor:sl-branch}, applied to the past side of
$\mathfrak T_1$ and the future side of $\mathfrak T_2$; they use one chart for each side,
the common system of the model chart for the transition maps, \ref{sl-V0}, and of
\ref{sl-V1} only the injectivity of the arcs through the slice, which \ref{vi-V1} gives for an
arrow; the hypothesis of Lemma~\ref{lem:sl-move} on the further germs is verified for arrows by
means of the small sets of Section~\ref{ss:vi-sections}, not by Lemma~\ref{lem:sl-sep}. The completeness at the centre holds because the labels of
the points of $\fM$ near $w_0$ lie in the rectangle of the arrow, respectively in its image
under $S$, whose momenta are $\delta_g$-inner classes of the rings; these points lie in the
interiors of the rings. By Lemma~\ref{lem:sl-sides}(b), $(\pi^-)^*\omega_1=\sigma_{1*}\Omega$
and $(\pi^+)^*\omega_2=\sigma_{2*}\Omega$ on $TM$, whence $j^+=(\sigma_{2*}/\sigma_{1*})j$ and
the identity for $S$. Here $\sigma_{2*}/\sigma_{1*}=\sigma_2/\sigma_1=\sigma_1\sigma_2$: for a
restricted model chart the second frames of the two charts are the compositions of one
rescaling with the maps $\Phi$ of Lemma~\ref{lem:ring-floquet}, which preserve the form up to
an exact form \textup{(}Remark~\ref{rem:pb-times}(3), (4), Lemma~\ref{lem:ring-floquet}(a)\textup{)},
so they have the same constant $c_2$. At the centre the labels are diffeomorphisms of\/ $\fM$ onto open sets
\textup{(}Section~\ref{ss:models-arrow}\textup{)}, so $j_0\ne0$, and $S$ is defined by
Lemma~\ref{lem:sl-surface}(d); at the centre it is $\pi_+\circ\pi_-^{-1}$ by the construction
of the arrow.
\end{proof}
}{}
\IfFileExists{sections/53-words-charts.tex}{\section{Return words}\label{sec:words-charts}

In this section we construct the route charts for the violations of the exclusions \ref{K1},
\ref{K2} of Section~\ref{sec:words}, in the local form of Section~\ref{sec:passage}, and for
the closed words of the two rings of an arrow. There are three types of configurations: an
excess of edges in a finite graph of positions (type E,
Proposition~\ref{prop:wo-E}), a root of unity among the eigenvalues of the derivative of the
word of a simple cycle of this graph (type C, Proposition~\ref{prop:wo-C}), and an infinite
repetition of a word converging to a hyperbolic fixed point (type R,
Proposition~\ref{prop:wo-R}). Lemma~\ref{lem:wo-reduction} shows that in the absence of these
configurations and of configurations of type P1 the hypotheses \ref{K1}, \ref{K2} hold.
The probes are those of Lemmas~\ref{lem:sl-move} and~\ref{lem:sl-label}: they move the future
side of one meeting together with its label and change the branch near one entry only
(Lemma~\ref{lem:wo-letter}). The combinatorial part (Sections~\ref{ss:wo-graph}
and~\ref{ss:wo-walks}) takes into account that the positions may be periodic points of the
step: the graph of positions has free and periodic vertices.

\subsection{Setting and frozen data}\label{ss:wo-setting}

\textbf{The data at the centre.} Fix a centre $(F_0,E_0)$, a route $\varrho$ and the data of a
frozen passage germ in the sense of Definition~\ref{def:sl-germ}: a twist chart\/ $\mathfrak
T_0$ of\/ $\Reg^\varrho_{F_0,E_0}$ \textup{(}or a twist chart on a restricted chart\textup{)}
with $q$ pairs, obtained from Proposition~\ref{prop:ring-normal} or
Proposition~\ref{prop:ring-family} with the margins of Proposition~\ref{prop:pb-twist}, or a
fold chart, a ring\/ $\fA$ of it, and a passage of\/ $\mathfrak T_0$ satisfying \ref{M1}, \ref{vi-V0} and
\ref{vi-V1}
\textup{(}Lemma~\ref{lem:vi-sections}\textup{)}. Let $(\tilde\fM^\circ,\pi_-,\pi_+)$ be its
lifted meeting surface
(Lemma~\ref{lem:ps-surface}), with the labels read at the index $0$, and $f$ the step on
$\Int\fA$. The ring carries the coordinates $(a,p)\in\T\times\mathsf P$ and the form
$\omega=dp\wedge da$; points and vectors are compared in local lifts $(a,p)\in\R^2$, and the
derivative of a $C^1$ map between open subsets of the annulus is the $2\times2$ matrix of the
derivative of a local lift. We put
\[
 J=\begin{pmatrix}0&-1\\1&0\end{pmatrix}.
\]
As in Section~\ref{ss:sl-setting}, the Hamiltonian field $X^\omega_h$ of a $C^1$ function $h$ on
the plane is defined by $\iota_{X^\omega_h}\omega=-dh$; in the coordinates $(a,p)$,
$X^\omega_h=-J\nabla h$ and $DX^\omega_h=-J\operatorname{Hess}h$. A matrix $\mathfrak l$ is
\emph{traceless} if $\operatorname{tr}\mathfrak l=0$; the traceless real $2\times2$ matrices
form $\mathfrak{sl}_2$, and $\mathfrak{sl}_2=\{JH:H=H^T\}$, since $\operatorname{tr}(JH)=0$ for
symmetric $H$, $J$ is invertible and both spaces have dimension three. Conjugation by an
invertible matrix maps $\mathfrak{sl}_2$ bijectively onto itself.

Let $\mathcal U\subset\tilde\fM^\circ\setminus\Sigma$ be a regular chart \textup{(}Section
\ref{ss:wd-meetings}\textup{)} contained in a member $\tilde\fM^\circ\cap\{s_1<s<s_1+d\}$ of
the cover of Section~\ref{ss:ps-labels}, and
\[
 S=S_{\mathcal U}=\pi_+\circ(\pi_-|_{\mathcal U})^{-1}:\pi_-(\mathcal U)\to\pi_+(\mathcal U),
\]
its branch. Words in the letters $S^{\pm1}$, $f^j$ are those of Section~\ref{ss:wd-words},
with $\mathcal D_f=\Int\fA$. Since $f$ maps $\Int\fA$ onto itself
\textup{(}\ref{ps-F1}\textup{)},
every letter $f^j$ is admissible at every point of\/ $\Int\fA$, and a word is admissible at
$x\in\Int\fA$ if and only if each letter $S$ is applied at a point of $\pi_-(\mathcal U)$ and
each letter $S^{-1}$ at a point of $\pi_+(\mathcal U)$; all intermediate points lie in
$\Int\fA$. Throughout, $(F_0,E_0)$ may be any pair for which these data exist; in
Lemma~\ref{lem:wo-reduction} it is a physical pair $(F,E)$.

\begin{definition}[positions, entries, uses]\label{def:wo-positions}
Let\/ $\mathsf w=g_k\cdots g_1$ be a word admissible at $x$, with the intermediate points
$x_0=x,x_1,\dots,x_k$. These are the \emph{positions} of\/ $(\mathsf w,x)$. A letter
$g_i\in\{S,S^{-1}\}$ is an \emph{$S$-letter}; its \emph{entry} is $z=x_{i-1}$ if\/ $g_i=S$
and $z=x_i=S^{-1}(x_{i-1})$ if\/ $g_i=S^{-1}$, and its \emph{sign} is $+$, respectively $-$.
Its \emph{input} is $x_{i-1}$ and its \emph{output} is $x_i$; so the input and the output
are $z,Sz$ for the sign $+$ and $Sz,z$ for the sign $-$. We say that the $S$-letter is a
\emph{use} of its entry. The set of the entries of\/ $(\mathsf w,x)$ is denoted by
$Z(\mathsf w,x)\subset\pi_-(\mathcal U)$; the \emph{meeting} of an entry $z$ is
$w_z=(\pi_-|_{\mathcal U})^{-1}(z)\in\mathcal U$.
\end{definition}

Distinct entries have distinct meetings, since $\pi_-$ is injective on $\mathcal U$. For an
infinite word $\cdots g_2g_1$ all of whose finite right segments are admissible at $x$ the
same definitions apply.

\smallskip\noindent\textbf{Arrows.} For an arrow (Section~\ref{ss:models-arrow}) the data are
two twist charts with the rings $\fA_1$, $\fA_2$ and the steps $f_1$, $f_2$, the meeting
surface in the slice $s=0$ with the labels $\pi_-$ \textup{(}first chart, index
$n_-<0$\textup{)}
and $\pi_+$ \textup{(}second chart, index $n_+>0$\textup{)}, the rectangle $\mathcal D$, an
open set\/ $\mathcal D'\subset\mathcal D$ which is small in the sense of
Section~\ref{ss:vi-sections}, and the restriction
$S=\pi_+\circ\pi_-^{-1}:\mathcal D'\to\T\times\mathsf P_2$; the regular chart is
$\mathcal U=\pi_-^{-1}(\mathcal D')$, and the words are the composable words of the two rings
(Section~\ref{ss:wd-words}), formed, as for the passages, with the domains
$\mathcal D_{f_i}=\Int\fA_i$ of the steps; this is the form in which the local \ref{K1},
\ref{K2} of an arrow are used in Proposition~\ref{prop:models-arrow}, which applies
Proposition~\ref{prop:wd-two} to invariant circles in the interiors of the rings. Positions
carry the number of their ring, $f_i^j$ is admissible everywhere on $\Int\fA_i$, and the words
considered for \ref{K1}, \ref{K2} are the closed ones. All statements and proofs below hold for arrows with the changes stated in
Remark~\ref{rem:wo-arrows}.

\smallskip\noindent\textbf{Fold passages.} For a fold passage
\textup{(}Section~\ref{ss:fx-passage}\textup{)} the chart\/ $\mathfrak T_0$ is a fold chart
and\/ $\fA$ is a fold ring. Everything in this section holds for them without changes: what
is used is requirement \ref{T1r} without the lower bound for the twist, the requirements
\ref{T2r}--\ref{T4r}, the invariance of the interior of the ring under the step and its
inverse, and the frozen objects, which Proposition~\ref{prop:pb-twist}\,(e) provides for
the fold charts. In the proof of Lemma~\ref{lem:wo-classes}\,(b) the statements cited there
are replaced by the following remark. A periodic point $y$ of the step, of the minimal
period $q$, is a point of a closed solution of the restricted system, whose image under\/
$\Xi\circ\imath$ is a cycle in\/ $\Reg$ by \ref{T2r}, the map\/ $\Xi\circ\imath$ being
injective \textup{(}Lemma~\ref{lem:fc-torus}\,(b)\textup{)}; the graph is invariant, so the
derivative of the return map of this cycle preserves the tangent space of the graph, on
which it is conjugate to $Df^q(y)$, and the eigenvalues of $Df^q(y)$ are multipliers of the
cycle. The statements of Section~\ref{sec:passage} which are cited below are replaced by
their analogues for the fold passages: Lemma~\ref{lem:fx-surface} for the meeting surface,
and the remarks of Section~\ref{ss:fx-passage} for the invariance of the interior of the
ring and for the bases of the points of the traces.

\smallskip\noindent\textbf{Frozen data.} We use the frozen objects of
Proposition~\ref{prop:pb-twist} and the frozen passage germs of Section~\ref{sec:sides}, with
the notation and conventions of Section~\ref{ss:sl-setting}: a map of $(\hat F,E)$ and of
further variables is \emph{regular with $k$ space derivatives} if it and its derivatives of
orders at most $k$ in the further variables are regular; $\Xi_0$ is the chart map,
$\overline{\mathcal R}$ the closure of the reading region, $\Phi^t_0$ the flow of the system of
the chart at the centre, and $\sigma_*\ne0$ the constant of Section~\ref{ss:sl-setting}: the
sign of the twist chart, divided by the constant $c_2$ of the second frame for a twist chart on
a restricted chart. Compositions and local inverses of maps which are regular with four space
derivatives are regular with four space derivatives: the space derivatives of a composition
are polynomials in those of the factors, and those of a local inverse are obtained by
differentiating the identity, as in the proof of Lemma~\ref{lem:sl-surface}(a); in both cases
Lemma~\ref{lem:rc-calculus}(a) applies, and Lemma~\ref{lem:rc-calculus}(d) gives the local
inverse itself. We use exactly the following facts.

\begin{enumerate}[label=\textup{(W\arabic*)},leftmargin=*]
\item\label{wo-W1} \emph{Frozen step} (Proposition~\ref{prop:pb-twist}\,(b),
Proposition~\ref{prop:pb-nested} for restricted charts, and \ref{sl-F2}). The frozen step
$f_{\hat F,E}=\varphi^{\hat F,E}_{d,0}$ is defined, for $(\hat F,E)$ in a neighbourhood
$\hat U_1\times J_1$ of\/ $(\mathsf eF_0,E_0)$, on an open set containing the compact ring
$\fA$; it is regular with four space derivatives, and $f_{\mathsf eF_0,E_0}=f$. Its local
inverses near the points of\/ $\fA$, obtained from the implicit function theorem of
Lemma~\ref{lem:rc-calculus}(d) \textup{(}$Df$ is invertible at the centre\textup{)}, are
regular with four space derivatives, by the remark above, on neighbourhoods which do not
depend on $(\hat F,E)$ near the centre. We do not use that $f_{\hat F,E}$ preserves $\omega$
for $(\hat F,E)\ne(\mathsf eF_0,E_0)$.
\item\label{wo-W2} \emph{Meeting germs} (Definition~\ref{def:sl-germ},
Lemmas~\ref{lem:sl-sides}, \ref{lem:sl-surface}). A meeting germ $\mathsf G$ with base point
$w\in\mathcal U$ consists of a past and a future germ with the base point $w$, with indices
$n^-_{\mathsf G}$, $n^+_{\mathsf G}$ (the indices of the representations of\/ $w$ on the two
traces; their signs are not used) and parameter balls $B^\pm$. Its frozen sides $W^\pm=w^\pm(B^\pm)$ lie in the slice
$\widehat{\mathcal V}_{s(w)}$, which carries the fixed form $\Omega=d\vartheta$; its frozen
meeting surface is $Z:D\to M$ with $\Pi\circ Z=\id_D$ for a linear map $\Pi$, and its labels on
the surface are $P^\pm=\pi^\pm\circ Z$, read at the indices $n^\pm_{\mathsf G}$. Its maps
$w^\pm$, $\ell^\pm$ are defined by the solutions of the frozen system from the points
$\mathsf W^u(t_0,\overline{B^-})$ to the slice, respectively from the slice to the points
$\mathsf W^s(t_0^+,\overline{B^+})$; we call them the \emph{defining solutions} of\/ $\mathsf
G$.
\item\label{wo-W3} \emph{Probes and locality} (Lemmas~\ref{lem:sl-move}, \ref{lem:sl-label},
Corollary~\ref{cor:sl-branch}, Lemma~\ref{lem:sl-sides}(c) and \ref{sl-F3}). Let $\mathsf G$ be
a meeting germ with base point $w_e$, let $\mathcal N_0$ be a neighbourhood of\/
$\Xi_0(w_e)$, and let $\mathsf g_1,\dots,\mathsf g_N$ be finitely many further germs whose base
points $w_i$ satisfy $\Xi_0(w_e)\notin\Xi_0(\{\Phi^t_0(w_i):|t|\le\tau_{\max}\})$. After
shrinking the parameter balls of\/ $\mathsf g_1,\dots,\mathsf g_N$ and of\/ $\mathsf G$, for
every
polynomial $h$ on the plane the probe of the future germ of\/ $\mathsf G$ with the function
$H_h$ of Lemma~\ref{lem:sl-label} is a $C^\infty$ curve $\epsilon\mapsto\hat F_\epsilon$ through
$\mathsf eF_0$ whose tangent vanishes outside a compact subset of\/ $\mathcal N_0\cap(\T^n
\times\mathcal U^\varrho)$ which does not contain $\Xi_0(w_e)$ and is disjoint from
$\Xi_0(\overline{\mathcal R})$; along it, with $E=E_0$, the frozen step is $f$, the maps of the
past germ of\/ $\mathsf G$ and of\/ $\mathsf g_1,\dots,\mathsf g_N$ are those of the centre,
and $\mathcal K_{\hat F_\epsilon,E_0}=\mathcal K_0$ at the points whose physical image lies
outside a neighbourhood $\mathcal N\subset\mathcal N_0$ of a short arc piece. Moreover, if
$\mathsf g$ is a germ whose defining solutions at the centre have physical images which do not
meet $\overline{\mathcal N_0}$, then the maps of\/ $\mathsf g$ are those of the centre along
every
$C^\infty$ curve $\hat F_\epsilon$ with $\mathcal K_{\hat F_\epsilon,E_0}=\mathcal K_0$ on the
reading region\/ $\mathcal R$ and at the points whose physical image lies outside
$\mathcal N_0$ \textup{(}hence along every probe of a germ with the neighbourhood
$\mathcal N_0$: by Lemma~\ref{lem:sl-move} and \ref{sl-F4}, \ref{sl-F5} such a probe does not
change the Hamiltonian outside a set whose physical image is contained in $\mathcal N_0$ and
has a closure disjoint from $\Xi_0(\overline{\mathcal R})$\textup{)}: indeed
$\mathcal K_{\hat F_\epsilon,E_0}
=\mathcal K_0$ on the reading region and on a neighbourhood of the defining solutions, so these
are solutions for all $\epsilon$, and the fibres and the restricted flow do not change
\textup{(}Lemma~\ref{lem:sl-sides}(c), \ref{sl-F3}\textup{)}. For such germs the frozen
meeting surfaces, labels and branches are then unchanged as well, being built from these maps.
\item\label{wo-W4} \emph{Separation} (Lemma~\ref{lem:vi-separation}). If\/ $w\ne w'$ are
points of\/ $\mathcal U$, the physical images of the solutions through them, in particular
of their arcs on $[-\tau_{\max},\tau_{\max}]$, are disjoint.
\end{enumerate}

\begin{remark}[on \ref{wo-W3}, \ref{wo-W4}]\label{rem:wo-W}
In \ref{wo-W3} the first part is Lemma~\ref{lem:sl-move} for the future germ of\/ $\mathsf G$
\textup{(}the past germ of\/ $\mathsf G$ plays the role of the future germ at $w_0$
there\textup{)},
with the probe of Lemma~\ref{lem:sl-label}; the second part, for germs whose defining solutions
avoid $\overline{\mathcal N_0}$, is the locality of Lemma~\ref{lem:sl-sides}(c) and
\ref{sl-F3}, as stated. It is needed in Proposition~\ref{prop:wo-R}, where the germs at the
limit entries must stay unchanged on fixed discs, while Lemma~\ref{lem:sl-move} only gives
unchanged maps after shrinking. Shrinking the parameter balls of a germ does not change its base
point, and the maps of the shrunk germ are restrictions of the old ones.

Property \ref{wo-W4} is Lemma~\ref{lem:vi-separation}\,(a): the points of\/ $\mathcal U$
are points of the lifted meeting set whose two labels lie in the ring, and their times
differ by less than $d$, because\/ $\mathcal U$ lies in one member of the cover. For an arrow
it holds by the definition of the small sets \textup{(}Section~\ref{ss:vi-sections}\textup{)}.
It implies the hypothesis $\Xi_0(w_e)\notin\Xi_0(\{\Phi^t_0(w_i):|t|\le\tau_{\max}\})$ of\/
\ref{wo-W3} for $w_e\ne w_i$ in $\mathcal U$ \textup{(}for passages this is also
Lemma~\ref{lem:sl-sep}\textup{)}.
\end{remark}

\begin{lemma}[germs at the meetings]\label{lem:wo-germ}
Let $w\in\mathcal U$ and $z=\pi_-(w)$. There is a meeting germ $\mathsf G$ with base point $w$,
and after shrinking it the following holds, with $n^\pm=n^\pm_{\mathsf G}$, $u_e=\Pi(w)$.
\begin{enumerate}[label=\textup{(\alph*)},leftmargin=*]
\item $W^-_0$ and $W^+_0$ are transverse at $w$, every parameter of both germs is complete at
the centre \textup{(}Lemma~\ref{lem:sl-sides}(b)\textup{)}, and $j_0(u_e)\ne0$.
\item The frozen branch $S_{\mathsf G}=P^+\circ(P^-|_{D_e})^{-1}$ of
Lemma~\ref{lem:sl-surface}(d) is defined on an open set $\mathcal D_e\ni f^{n^-}(z)$ for
$(\hat F,E)$ near the centre, and it is regular with four space derivatives; at the centre
$S_{\mathsf G}=f^{n^+}\circ S\circ f^{-n^-}$ near $f^{n^-}(z)$.
\item There are an open disc $D_{\mathsf G}\ni z$ and a neighbourhood $\hat U_{\mathsf G}\times
J_{\mathsf G}$ of the centre such that the \emph{branch germ at the index $0$}
\[
 S^{\mathsf G}_{\hat F,E}=f^{-n^+}_{\hat F,E}\circ S_{\mathsf G,\hat F,E}\circ f^{n^-}_{\hat F,E}
\]
is defined on $D_{\mathsf G}$, regular with four space derivatives, and $S^{\mathsf G}_{\mathsf
eF_0,E_0}=S$ on $D_{\mathsf G}$; here $f^{n^-}$ and $f^{-n^+}$ are compositions of the frozen
step or of its local inverses \textup{(}\ref{wo-W1}\textup{)}, according to the signs of the
indices. Its local inverse near $S(z)$ is regular with four space derivatives.
\end{enumerate}
\end{lemma}

\begin{proof}
Since $w\in\tilde\fM^\circ$, it lies on both lifted traces with labels in $\Int\fA$:
$w=\hat w^{n^-}_-(Q,p^-)=\hat w^{n^+}_+(Q,p^+)$ with admissible indices and the data of
\ref{ps-b1}, and condition (iv) of Definition~\ref{def:sl-germ} can be met (remark after the
definition); this gives the meeting germ. The labels of\/ $w$ lie in the interior of the
ring, so by Lemma~\ref{lem:sl-sides}(b), after shrinking, every parameter is complete at the
centre.

(a) Let\/ $\mathbb H$ be the map of Lemma~\ref{lem:sl-sides}(d), a $C^1$ diffeomorphism of a
neighbourhood $O_{\mathcal S}$ of\/ $w$ in $\hat{\mathcal S}$ onto a neighbourhood $O$ of\/ $w$
in the slice, with $\mathbb H(\hat{\mathcal W}^\pm\cap O_{\mathcal S})=W^\pm_0\cap O$ and
$\pi^\pm_0\circ\mathbb H=f^{n^\pm}\circ\pi_\pm$ on $\hat{\mathcal W}^\pm\cap O_{\mathcal S}$
\textup{(}the label read at the index $n$ is $f^n\circ\pi_\pm$,
Lemma~\ref{lem:ps-bases}(b)\textup{)}; we use one $O_{\mathcal S}$ for both germs. As
$\mathbb H$ restricts to diffeomorphisms of\/ $\hat{\mathcal W}^\pm\cap O_{\mathcal S}$ onto
open subsets of\/ $W^\pm_0$, $d\mathbb H(T_w\hat{\mathcal W}^\pm)=T_wW^\pm_0$, and
\ref{M1} gives $T_wW^-_0+T_wW^+_0=d\mathbb H(T_w\hat{\mathcal S})$, the whole tangent space of
the slice. Since $\mathbb H$ is injective, it maps $\tilde\fM\cap O_{\mathcal S}$ onto
$W^-_0\cap W^+_0\cap O$, which near $w$ is $Z_0(D)$ (Lemma~\ref{lem:sl-surface}(a), with a linear map $\Pi$ invertible on
$T_wW^-_0\cap T_wW^+_0$). So
$\psi=\Pi\circ\mathbb H$ is a $C^1$ diffeomorphism of a neighbourhood of\/ $w$ in
$\tilde\fM^\circ$ onto a neighbourhood of\/ $u_e$ in $D$, with inverse
$\mathbb H^{-1}\circ Z_0$, and
\begin{equation}\label{eq:wo-germ}
 P^\pm_0\circ\psi=\pi^\pm_0\circ Z_0\circ\psi=\pi^\pm_0\circ\mathbb H=f^{n^\pm}\circ\pi_\pm
\end{equation}
near $w$. As $w\notin\Sigma$, $\pi_-$ is a local diffeomorphism of\/ $\tilde\fM^\circ$ at $w$;
hence $P^-_0$ is a local diffeomorphism at $u_e$ and $j_0(u_e)\ne0$.

(b) The first assertion is Lemma~\ref{lem:sl-surface}(d) with this $u_e$, and
$P^-_0(u_e)=f^{n^-}(z)$ by \eqref{eq:wo-germ}. For $w'\in\mathcal U$ near $w$, $\psi(w')\in
D_e$ and $P^-_0(\psi(w'))=f^{n^-}(\pi_-(w'))$, so $(P^-_0|_{D_e})^{-1}(f^{n^-}\pi_-(w'))=
\psi(w')$ and $S_{\mathsf G,0}(f^{n^-}\pi_-(w'))=P^+_0(\psi(w'))=f^{n^+}(\pi_+(w'))=
f^{n^+}(S(\pi_-(w')))$. The points $\pi_-(w')$ fill a neighbourhood of\/ $z$.

(c) Choose $D_{\mathsf G}$ with compact closure in the neighbourhood of\/ $z$ of (b), so that
$f^{n^-}(\overline{D_{\mathsf G}})\subset\mathcal D_e$ at the centre. By the continuity of
regular maps and the compactness of\/ $\overline{D_{\mathsf G}}$ the same inclusion holds for
$f^{n^-}_{\hat F,E}$ with $(\hat F,E)$ near the centre, and the points
$S_{\mathsf G,\hat F,E}(f^{n^-}_{\hat F,E}(y))$, $y\in\overline{D_{\mathsf G}}$, lie in a
compact neighbourhood of\/ $f^{n^+}(S(\overline{D_{\mathsf G}}))\subset\Int\fA$ on which the
iterates $f^{-n^+}_{\hat F,E}$ \textup{(}compositions of local inverses of the frozen step, or
of the frozen step, according to the sign of $n^+$\textup{)} are defined \textup{(}after
shrinking $D_{\mathsf G}$ and the neighbourhood of the centre\textup{)}. The composition is
regular with four space derivatives by the remark before \ref{wo-W1}, and at the centre it is
$S$ by (b). The local inverse near $S(z)$ follows from Lemma~\ref{lem:rc-calculus}(d), since
$DS(z)$ is invertible, and it is regular with four space derivatives by the same remark.
\end{proof}

\begin{lemma}[frozen words]\label{lem:wo-frozen}
Let\/ $\mathsf w=g_k\cdots g_1$ be a word admissible at $y_0$ \textup{(}at the
centre\textup{)}. A
\emph{germ assignment} for $(\mathsf w,y_0)$ assigns to each $S$-letter $t$ of\/
$(\mathsf w,y_0)$ a meeting germ $\mathsf G_t$ as in Lemma~\ref{lem:wo-germ}, with base point in
$\mathcal U$, whose disc $D_{\mathsf G_t}$ contains the entry $z_t$ of the letter; the
\emph{standard} assignment gives to every use of an entry $z$ one fixed germ with the base
point $w_z$. For the $i$-th letter put $\mathsf g_{i,\hat F,E}=f^j_{\hat F,E}$ if\/
$g_i=f^j$, $\mathsf g_{i,\hat F,E}=S^{\mathsf G_t}_{\hat F,E}$ if\/ $g_i=S$ is the $S$-letter
$t$, and $\mathsf g_{i,\hat F,E}=(S^{\mathsf G_t}_{\hat F,E})^{-1}$, the local inverse near
$S(z_t)$, if\/ $g_i=S^{-1}$. There are a neighbourhood $\hat U\times J$ of the centre and a
neighbourhood $V$ of\/ $y_0$ such that for $(\hat F,E)\in\hat U\times J$ the \emph{frozen word}
$\mathsf w_{\hat F,E}=\mathsf g_{k,\hat F,E}\circ\dots\circ\mathsf g_{1,\hat F,E}$ is defined
on $V$, each partial composition maps $V$ into a prescribed neighbourhood of the corresponding
position of\/ $(\mathsf w,y_0)$, the map $(\hat F,E,y)\mapsto\mathsf w_{\hat F,E}(y)$ is regular
with four space derivatives, and $\mathsf w_{\mathsf eF_0,E_0}=\mathsf w$ on $V$.
\end{lemma}

\begin{proof}
The letters $f^j_{\hat F,E}$ are compositions of\/ $f^{\pm1}_{\hat F,E}$, defined near the
centre positions, which lie in $\Int\fA$ \textup{(}\ref{wo-W1}\textup{)}; the letters
$S^{\pm1}$ are given by Lemma~\ref{lem:wo-germ}(c), the letter $S$ being applied near $z_t\in
D_{\mathsf G_t}$ and $S^{-1}$ near $S(z_t)$. Argue by induction on $k$: if the composition of
the first $i-1$ letters is defined on $V_{i-1}$, maps it into the domain of\/ $\mathsf g_i$ near
$x_{i-1}$ and is regular with four space derivatives, then by the continuity of regular maps
\textup{(}Lemma~\ref{lem:rc-regular}\textup{)} there are smaller neighbourhoods on which the
composition with $\mathsf g_i$ is defined and maps into a prescribed neighbourhood of\/ $x_i$,
and it is regular with four space derivatives by the remark before \ref{wo-W1}. At the centre all letters are those of\/ $\mathsf w$, by Lemma~\ref{lem:wo-germ}(c).
\end{proof}

\subsection{Variation of one letter}\label{ss:wo-letter}

\begin{lemma}[variation of one letter]\label{lem:wo-letter}
Let\/ $\mathsf G$ be a meeting germ at $w_e\in\mathcal U$ as in Lemma~\ref{lem:wo-germ}, with
$n^\pm=n^\pm_{\mathsf G}$, and put $z_e=\pi_-(w_e)$, $y_e=S(z_e)$, $y^n=f^{n^+}(y_e)$. Let
$\mathcal N_0$ be a neighbourhood of\/ $\Xi_0(w_e)$ and $\mathsf g_1,\dots,\mathsf g_N$ finitely
many meeting germs with base points in $\mathcal U\setminus\{w_e\}$. After shrinking the
parameter balls of\/ $\mathsf G$ and of the $\mathsf g_i$, for every polynomial $h$ on the plane
there is a probe path $\epsilon\mapsto\hat F_\epsilon$, the probe of\/ \ref{wo-W3}, with the
following properties; $\dvar=\partial_\epsilon|_{\epsilon=0}$ at $E=E_0$, which for a regular
map is its first variation in the direction of the tangent $\hat P_h$ of the path
\textup{(}Corollary~\ref{lem:rc-curve}\textup{)}.
\begin{enumerate}[label=\textup{(\alph*)},leftmargin=*]
\item The frozen step is $f$ for all $\epsilon$; hence the continued periodic points of
Lemma~\ref{lem:wo-classes}(c) do not change.
\item The branch germs $S^{\mathsf g_i}$ at the index $0$ are those of the centre on
$D_{\mathsf g_i}$, and so is $S^{\mathsf g}$ for every germ $\mathsf g$ whose defining solutions
avoid $\overline{\mathcal N_0}$. The tangent vanishes outside a compact subset of\/
$\mathcal N_0\cap(\T^n\times\mathcal U^\varrho)$.
\item $\dvar S^{\mathsf G}(z_e)=\sigma_*\,Df^{-n^+}(y^n)\,X^\omega_h(y^n)$, and if\/ $dh(y^n)=0$,
then $\dvar S^{\mathsf G}(z_e)=0$ and
\[
 \dvar\bigl(DS^{\mathsf G}\bigr)(z_e)=\mathfrak l\,DS(z_e),\qquad
 \mathfrak l=\sigma_*\,Df^{-n^+}(y^n)\,DX^\omega_h(y^n)\,Df^{n^+}(y_e).
\]
\item For the inverse letter, $\dvar(S^{\mathsf G})^{-1}(y_e)=-DS(z_e)^{-1}\dvar
S^{\mathsf G}(z_e)$, and if\/ $dh(y^n)=0$, then $\dvar\bigl(D(S^{\mathsf G})^{-1}\bigr)(y_e)=
-DS(z_e)^{-1}\mathfrak l=\mathfrak l'\,DS(z_e)^{-1}$ with
$\mathfrak l'=-DS(z_e)^{-1}\mathfrak l\,DS(z_e)$.
\end{enumerate}
Consequently, the value $\dvar S^{\mathsf G}(z_e)$ is arbitrary \textup{(}take $h$
linear\textup{)}, and with the value not varied $\dvar(DS^{\mathsf G})(z_e)=\mathfrak
l\,DS(z_e)$
with an arbitrary $\mathfrak l\in\mathfrak{sl}_2$ \textup{(}take $h$ quadratic with
$dh(y^n)=0$\textup{)}; for the inverse letter $\mathfrak l'$ is arbitrary in $\mathfrak{sl}_2$
as well. Shrinking the germs keeps $z_e\in D_{\mathsf G}$ and the base entries of the
$\mathsf g_i$ in their discs \textup{(}Lemma~\ref{lem:wo-germ} for the shrunk germs, with
smaller discs\textup{)}.
\end{lemma}

\begin{proof}
By \ref{wo-W4} \textup{(}Remark~\ref{rem:wo-W}\textup{)} the germs $\mathsf g_i$ satisfy the
hypothesis of\/ \ref{wo-W3}, and we take the probe of\/ \ref{wo-W3}. Then (a) and the first
part of (b) hold, the second part of (b) is the locality statement of\/ \ref{wo-W3}, and the
branch germs are built from the maps of the germs and the frozen step. The identities of
Lemma~\ref{lem:sl-sides}(b) hold at the centre near $w_e$ for both sides
(Lemma~\ref{lem:wo-germ}(a)), so Corollary~\ref{cor:sl-branch} applies at $x_e=f^{n^-}(z_e)$,
with $S_{\mathsf G,0}(x_e)=y^n$:
\[
 \dvar S_{\mathsf G}(x_e)=\sigma_* X^\omega_h(y^n),\qquad
 \dvar DS_{\mathsf G}(x_e)=\sigma_* DX^\omega_h(y^n)\,DS_{\mathsf G,0}(x_e).
\]
Since the frozen step is not varied, near $z_e$
\[
 S^{\mathsf G}_\epsilon=f^{-n^+}\circ S_{\mathsf G,\epsilon}\circ f^{n^-},\qquad
 \dvar S^{\mathsf G}(z_e)=Df^{-n^+}(y^n)\,\dvar S_{\mathsf G}(x_e),
\]
the first formula of (c). Differentiating
\[
 DS^{\mathsf G}_\epsilon(z_e)=Df^{-n^+}\bigl(S_{\mathsf G,\epsilon}(x_e)\bigr)\,
 DS_{\mathsf G,\epsilon}(x_e)\,Df^{n^-}(z_e)
\]
\textup{(}the first variations commute with the space
derivatives, as remarked after Lemma~\ref{lem:sl-move}\textup{)} we get, if\/ $dh(y^n)=0$ and
hence $\dvar S_{\mathsf G}(x_e)=0$,
\[
 \dvar(DS^{\mathsf G})(z_e)=Df^{-n^+}(y^n)\,\sigma_* DX^\omega_h(y^n)\,DS_{\mathsf G,0}(x_e)\,
 Df^{n^-}(z_e)=\mathfrak l\,DS(z_e),
\]
because $DS_{\mathsf G,0}(x_e)Df^{n^-}(z_e)=Df^{n^+}(y_e)DS(z_e)$ by the identity
$S_{\mathsf G,0}\circ f^{n^-}=f^{n^+}\circ S$ of Lemma~\ref{lem:wo-germ}(b), and
$Df^{-n^+}(y^n)=Df^{n^+}(y_e)^{-1}$.

(d) The local inverse $(u,y)\mapsto(S^{\mathsf G}_\epsilon)^{-1}(y)$ is $C^1$ near $(0,y_e)$
together with its first space derivative \textup{(}Lemma~\ref{lem:wo-germ}(c) and the regularity
along the curve\textup{)}. Differentiating $S^{\mathsf G}_\epsilon((S^{\mathsf G}_\epsilon)^{-1}
(y_e))=y_e$ gives the first formula, and if\/ $dh(y^n)=0$ the variation of the point vanishes
and
differentiating the inverse matrix gives
\begin{align*}
 \dvar\bigl(D(S^{\mathsf G})^{-1}\bigr)(y_e)&=-DS(z_e)^{-1}\bigl(\dvar(DS^{\mathsf G})(z_e)+
 D^2S(z_e)[\dvar(S^{\mathsf G})^{-1}(y_e)]\bigr)DS(z_e)^{-1}\\
 &=-DS(z_e)^{-1}\mathfrak l .
\end{align*}
The consequences: for linear $h$, $X^\omega_h(y^n)=-J\nabla h$ is an arbitrary vector and
$Df^{-n^+}(y^n)$ is invertible; for quadratic $h$ with $dh(y^n)=0$, $DX^\omega_h(y^n)=
-J\operatorname{Hess}h$ is an arbitrary element of\/ $\mathfrak{sl}_2$, and $\mathfrak l$,
$\mathfrak l'$ are obtained from it by conjugations and the nonzero factor $\pm\sigma_*$.
\end{proof}

For a probe path of Lemma~\ref{lem:wo-letter} we say that it is a probe \emph{at the germ
$\mathsf G$}, a \emph{value probe} if\/ $h$ is linear and a \emph{derivative probe} if\/
$dh(y^n)=0$. The next lemma is the chain rule along such a probe.

\begin{lemma}[variation of a word]\label{lem:wo-word-var}
Let\/ $\mathsf w=g_k\cdots g_1$ be admissible at $y_0$, with a germ assignment, and let
$\epsilon\mapsto\hat F_\epsilon$ be a probe at a germ $\mathsf G$ with base point $w_z$ such
that every germ of the assignment other than $\mathsf G$ is unchanged along it, and such that
the $S$-letters to which $\mathsf G$ is assigned, say $t_1,\dots,t_r$, all have the entry $z$.
Let\/ $\mathsf w^{>}_{t}$ be the word formed by the letters of\/ $\mathsf w$ after the
$S$-letter $t$, and $o_t$ the output of\/ $t$. Then
\begin{equation}\label{eq:wo-word-var}
 \dvar\mathsf w(y_0)=\sum_{l=1}^rD\mathsf w^{>}_{t_l}(o_{t_l})\,E_{t_l}\,\dvar S^{\mathsf G}(z),
\end{equation}
with $E_t=I$ for the sign $+$ and $E_t=-DS(z)^{-1}$ for the sign $-$, where $\mathsf w$ denotes
the frozen word of Lemma~\ref{lem:wo-frozen}. If\/ $r=1$ and the probe is a derivative probe,
then the positions of\/ $(\mathsf w,y_0)$ are not varied and
$\dvar D\mathsf w(y_0)=D\mathsf w^{>}_{t_1}(o_{t_1})\,\mathfrak m\,DT(\iota)\,
D\mathsf w^{<}(y_0)$, where $T=S^{\pm1}$ is the letter $t_1$, $\iota$ its input,
$\mathsf w^{<}$ the word before it, and $\mathfrak m=\mathfrak l$ or $\mathfrak l'$ of
Lemma~\ref{lem:wo-letter}, according to the sign.
\end{lemma}

\begin{proof}
By Lemma~\ref{lem:wo-frozen}, $\mathsf w_\epsilon=\mathsf g_{k,\epsilon}\circ\dots\circ
\mathsf g_{1,\epsilon}$ near $y_0$, and by the chain rule $\dvar\mathsf w(y_0)=\sum_{i=1}^k
D(g_k\cdots g_{i+1})(x_i)\,\dvar\mathsf g_i(x_{i-1})$. The letters $f^j$ and the letters with
germs other than $\mathsf G$ do not change near their positions
\textup{(}Lemma~\ref{lem:wo-letter}(a) and the hypothesis\textup{)}, so
$\dvar\mathsf g_i(x_{i-1})=0$ for them, and for the letters $t_l$ the variation is
$\dvar S^{\mathsf G}(z)$ or $-DS(z)^{-1}\dvar S^{\mathsf G}(z)$ by Lemma~\ref{lem:wo-letter}(d).
If\/ $r=1$ and $dh(y^n)=0$, all these terms vanish, the positions are not varied, and in
$D\mathsf w_\epsilon(y_0)=D\mathsf w^{>}_\epsilon\cdot D\mathsf g_{t_1,\epsilon}\cdot
D\mathsf w^{<}_\epsilon$ only the middle factor contributes; its variation is $\mathfrak m\,
DT(\iota)$ by Lemma~\ref{lem:wo-letter}(c), (d).
\end{proof}

\subsection{The graph of positions}\label{ss:wo-graph}

\begin{definition}[graph of positions]\label{def:wo-graph}
Let $Z\subset\pi_-(\mathcal U)$ be a finite or countable set of entries. Two points $y,y'$ of\/
$\Int\fA$ are \emph{equivalent} if\/ $y'=f^j(y)$ for some $j\in\Z$; the class of\/ $y$ is
$[y]$. The \emph{graph of positions} $\mathsf G(Z)$ is the multigraph whose vertices are the
classes $[z]$, $[Sz]$, $z\in Z$, and whose edges are the elements of\/ $Z$, the edge $z$
joining its \emph{tail} $[z]$ to its \emph{head} $[Sz]$ \textup{(}loops and parallel edges
are allowed\textup{)}. A vertex is \emph{periodic} if it is the class of a periodic point of\/
$f$ and \emph{free} otherwise. For a finite set $Z'\subset Z$ let $e(Z')=|Z'|$ and let
$v_{\mathrm{free}}(Z')$ be the number of free vertices among the tails and heads of the edges of
$Z'$. The set $Z$ has an \emph{excess} if\/ $e(Z')>v_{\mathrm{free}}(Z')$ for some finite
$Z'\subset Z$. For two rings, the classes are taken in $\Int\fA_1$ and in $\Int\fA_2$
\textup{(}with $f_1$, respectively $f_2$\textup{)} and carry the number of their ring; tails
lie in ring~$1$ and heads in ring~$2$.
\end{definition}

\input{figures/fig-word-graph}

Figure~\ref{fig:word-graph} shows a word with its positions and entries and its graph of
positions. A \emph{path} in a multigraph is a sequence $a_0,g_1,a_1,\dots,g_m,a_m$ of pairwise distinct
vertices $a_i$ and edges $g_i$ joining $a_{i-1}$ and $a_i$; a \emph{simple cycle} is a set of
$c\ge1$ distinct edges $g_1,\dots,g_c$ together with $c$ distinct vertices $a_1,\dots,a_c$
such that $g_i$ joins $a_i$ and $a_{i+1}$ \textup{(}$a_{c+1}=a_1$\textup{)}; for $c=1$ it is a
loop, for $c=2$ a pair of parallel edges. The degree of a vertex counts a loop twice. A
multigraph is connected if any two vertices are joined by a path, and a \emph{tree} if it is
connected and has no simple cycle. A component of\/ $\mathsf G(Z)$ is a maximal connected
subgraph.

\begin{lemma}[classes and periodic points]\label{lem:wo-classes}
\begin{enumerate}[label=\textup{(\alph*)},leftmargin=*]
\item If\/ $[y]$ is free, then for $y'\in[y]$ the integer $j$ with $f^j(y)=y'$ is unique. If\/
$y$ is periodic with minimal period $q$, every point of\/ $[y]$ has minimal period $q$ and
$j$ is unique modulo $q$.
\item If\/ $\Reg_{F_0,E_0}$ satisfies \ref{Pe1} and $y\in\Int\fA$ is a periodic point of\/ $f$
with minimal period $q$, then no eigenvalue of\/ $Df^{kq}(y)$, $k\in\Z\setminus\{0\}$, is a root
of unity; in particular $Df^{kq}(y)-I$ is invertible.
\item Let $y_0\in\Int\fA$ be a periodic point of\/ $f$ with minimal period $q$ such that
$Df^q(y_0)-I$ is invertible. There are a neighbourhood $\hat U\times J$ of the centre, $r>0$
and a regular map $(\hat F,E)\mapsto y(\hat F,E)$, the \emph{continued periodic point}, with
$y(\mathsf eF_0,E_0)=y_0$, such that for $(\hat F,E)\in\hat U\times J$ the point
$y(\hat F,E)$ is the only fixed point of\/ $f^q_{\hat F,E}$ in the disc of radius $r$ about
$y_0$.
\end{enumerate}
\end{lemma}

\begin{proof}
(a) If\/ $f^j(y)=f^{j'}(y)$ with $j\ne j'$, then $y$ is periodic. If\/ $y$ has minimal period
$q$, then so has $f^i(y)$, and $f^j(y)=f^{j'}(y)$ if and only if\/ $q\mid j-j'$.

(b) In lifted coordinates the orbit $(a_i,p_i)$ of\/ $y$ satisfies $a_q=a_0+M$, $p_q=p_0$ for an
integer $M$, and $q$ is the smallest positive integer with this property for some integer
\textup{(}it is the minimal period on $\T\times\mathsf P$\textup{)}. Since $\fA\subset\T\times
\mathsf P''$, Lemma~\ref{lem:ring-action} gives a cycle $\gamma$ in $\Reg_{F_0,E_0}$, and by
Proposition~\ref{prop:ring-cycles}(a) \textup{(}Proposition~\ref{prop:ring-restricted}(b) for
restricted charts\textup{)} the eigenvalues of\/ $Df^q(y)$ are multipliers of $\gamma$. By
\ref{Pe1} they are not roots of unity. The eigenvalues of\/ $Df^{kq}(y)=(Df^q(y))^k$ are the
$k$-th powers of those of\/ $Df^q(y)$, and a $k$-th power of a number which is not a root of
unity is not a root of unity.

(c) In a lift near $y_0$ the map $(\hat F,E,y)\mapsto f^q_{\hat F,E}(y)-y$ is regular
\textup{(}Lemma~\ref{lem:wo-frozen}\textup{)}, vanishes at the centre and has the invertible
derivative $Df^q(y_0)-I$ in $y$. The implicit function theorem of
Lemma~\ref{lem:rc-calculus} gives the regular solution, unique in a disc of radius $r$ for
$(\hat F,E)$ near the centre.
\end{proof}

\begin{lemma}[counting]\label{lem:wo-count}
Let $H$ be a finite connected multigraph with $v$ vertices and $e$ edges. Then $e\ge v-1$; if\/
$e=v-1$, then $H$ has no simple cycle; if\/ $e=v$, then $H$ has exactly one simple cycle.
\end{lemma}

\begin{proof}
Induction on $v$. If\/ $v=1$, all edges are loops, and each loop is a simple cycle; so the
assertions hold. Let $v\ge2$. If\/ $H$ has a vertex $a$ of degree one, remove $a$ and its edge.
The result $H'$ is connected \textup{(}an interior vertex of a path has degree at least two
in the path, so no path between two other vertices passes through $a$\textup{)} and has
$v-1$ vertices and $e-1$ edges; every vertex of a simple cycle has degree two in the cycle,
so the simple cycles of\/ $H$ and $H'$ are the same, and the assertions for $H$ follow from
those for $H'$. If\/ $H$ has no vertex of degree one, all degrees are at least two (degree zero
is excluded by connectedness), so $2e\ge2v$; hence $e\ge v$, the case $e=v-1$ does not occur,
and if\/ $e=v$ all degrees equal two. In the latter case $H$ has no loop (a vertex with a loop
would have no other edge, contrary to connectedness and $v\ge2$). Start at a vertex $a_0$,
leave it along an edge $g_1$ to $a_1$, and from each $a_i$ continue along the edge at $a_i$
other than $g_i$; stop at the first $m$ for which $a_m\in\{a_0,\dots,a_{m-1}\}$. The edge
$g_m$ is not among $g_1,\dots,g_{m-1}$ \textup{(}$a_{m-1}$ is not an end of\/ $g_i$, $i<m-1$,
and $g_m\ne g_{m-1}$\textup{)}, and $a_m=a_0$, since a vertex $a_i$, $0<i<m$, already has the
two edges $g_i,g_{i+1}$. So $a_0,\dots,a_{m-1}$ and $g_1,\dots,g_m$ form a simple cycle; its
vertices have no further edges, so by connectedness it is all of\/ $H$. A simple cycle of\/ $H$
contains, with each of its vertices, both edges at this vertex, hence all edges: it is $H$.
\end{proof}

\begin{lemma}[no excess]\label{lem:wo-structure}
Let $Z$ have no excess. Then every component $K$ of\/ $\mathsf G(Z)$ satisfies:
\begin{enumerate}[label=\textup{(\alph*)},leftmargin=*]
\item $K$ contains at most one periodic vertex;
\item if\/ $K$ contains a periodic vertex, then $K$ is a tree;
\item $K$ contains at most one simple cycle.
\end{enumerate}
\end{lemma}

\begin{proof}
For a finite connected subgraph $H$ of\/ $K$ formed by a finite set $Z'$ of edges and their
ends,
the hypothesis gives $e(H)\le v_{\mathrm{free}}(H)=v(H)-v_{\mathrm{per}}(H)$, where
$v_{\mathrm{per}}$ counts the periodic vertices. (a) If\/ $a\ne a'$ are periodic vertices of\/
$K$, let $H$ be a path joining them; then $e(H)=v(H)-1$ and $v_{\mathrm{per}}(H)\ge2$, a
contradiction. (b) If\/ $K$ contains a periodic vertex $a$ and a simple cycle $\Gamma$, let $H$
be the union of\/ $\Gamma$ and of a path from $a$ to a vertex of\/ $\Gamma$. It is finite and
connected and $e(H)\le v(H)-1$, so by Lemma~\ref{lem:wo-count} $e(H)=v(H)-1$ and $H$ has no
simple cycle, which is absurd. (c) If\/ $\Gamma_1\ne\Gamma_2$ are simple cycles of\/ $K$, let
$H$ be their union with a path joining them; then $e(H)\le v(H)$, and by
Lemma~\ref{lem:wo-count} $H$ has at most one simple cycle, which is absurd.
\end{proof}

We need the following elementary facts on trees and on graphs with one cycle.

\begin{lemma}[depth]\label{lem:wo-depth}
\begin{enumerate}[label=\textup{(\alph*)},leftmargin=*]
\item In a tree there is exactly one path between any two vertices; a tree has no loops and no
parallel edges.
\item Let $K$ be a tree and $r$ a vertex of\/ $K$, and let the \emph{depth} $d(a)$ be the
length of the path from $r$ to $a$. Every edge joins two vertices whose depths differ by one.
Every vertex $a\ne r$ has exactly one edge to a vertex of smaller depth, the \emph{parent
edge}; all other edges at $a$, and all edges at $r$, lead to vertices of larger depth.
\item Let $K$ be connected with exactly one simple cycle $C$. Removing the edges of\/ $C$
leaves a forest each of whose components contains exactly one vertex of\/ $C$, its
\emph{root}. Let $d(a)$ be the depth of\/ $a$ in its component, rooted at its root. Then the
edges of\/ $C$ join vertices of depth zero, and every other edge joins two vertices whose
depths differ by one; the statements of\/ \textup{(b)} hold for the vertices of positive
depth, and the edges at a vertex of\/ $C$ which are not in $C$ lead to vertices of depth one.
\end{enumerate}
\end{lemma}

\begin{proof}
(a) A loop or two parallel edges form a simple cycle. Let
$(a_0,g_1,\dots,a_m)$, $(b_0,g'_1,\dots,b_n)$ be distinct paths with $a_0=b_0$, $a_m=b_n$, and
let $i$ be the least index with $(g_{i+1},a_{i+1})\ne(g'_{i+1},b_{i+1})$ \textup{(}it exists,
since a path whose end is repeated earlier is not a path\textup{)}; so $a_i=b_i$. Let $l>i$ be
the least index with $a_l\in\{b_{i+1},\dots,b_n\}$, say $a_l=b_s$. If\/ $l=s=i+1$, then
$g_{i+1}\ne g'_{i+1}$ are parallel edges. Otherwise the vertices
$a_i,\dots,a_l=b_s,b_{s-1},\dots,b_{i+1}$ are distinct and the edges
$g_{i+1},\dots,g_l,g'_s,\dots,g'_{i+1}$ form a simple cycle. Both contradict the definition of
a tree.

(b) Let $P_a$ be the path from $r$ to $a$ and let an edge $g$ join $a$ and $a'$. If\/
$a'\notin P_a$, then $P_a$ followed by $g$ is a path from $r$ to $a'$, so it is $P_{a'}$ and
$d(a')=d(a)+1$. Otherwise $a'\in P_a$, the initial segment of\/ $P_a$ ending at $a'$ is
$P_{a'}$, and if\/ $a'$ were not the vertex preceding $a$ on $P_a$, or $g$ not the last edge
of\/ $P_a$, then $g$ and the final segment of\/ $P_a$ from $a'$ to $a$ would form a simple cycle
or two parallel edges. So either $d(a')=d(a)+1$, or $g$ is the last edge of\/ $P_a$ and
$d(a')=d(a)-1$.

(c) A simple cycle of the remaining graph $F$ would be a simple cycle of\/ $K$ different from
$C$; so the components of\/ $F$ are trees. A component $T$ of\/ $F$ containing two vertices
$c\ne c'$ of\/ $C$ would contain a path between them using no edge of\/ $C$; its part between
$c$ and the first later vertex $c''$ of\/ $C$ on it meets the vertex set of\/ $C$ only at its
ends, and together with one of the two arcs of\/ $C$ from $c''$ to $c$ it would form a simple
cycle different from $C$.
If\/ $T$ contained no vertex of\/ $C$, a shortest path in $K$ from a vertex of\/ $T$ to the
vertex set of\/ $C$ would use no edge of\/ $C$ before its last vertex, hence would lie in $T$
and
end at a vertex of\/ $C$ in $T$. An edge not in $C$ joining two vertices of\/ $C$ (a loop
included) would lie in a component of\/ $F$ with two vertices of\/ $C$ or would be a second
simple cycle. The remaining assertions follow from (b) applied to the trees.
\end{proof}

\subsection{Excess of edges}\label{ss:wo-E}

\begin{definition}[types E, C, R]\label{def:wo-types}
At the centre, for the branch $S$ of a regular chart $\mathcal U$ as above:
\begin{enumerate}[label=\textup{(\roman*)},leftmargin=*]
\item A \emph{configuration of type E} is a finite set\/ $Z\subset\pi_-(\mathcal U)$ with
$e(Z)>v_{\mathrm{free}}(Z)$ such that for every periodic point $y$ of\/ $f$ in $Z\cup S(Z)$,
with minimal period $q$, the matrix $Df^q(y)-I$ is invertible.
\item A \emph{configuration of type C} is a finite set $Z=\{g_1,\dots,g_v\}\subset
\pi_-(\mathcal U)$ forming a simple cycle of\/ $\mathsf G(Z)$ whose $v$ vertices
$\nu_1,\dots,\nu_v$ are free, $g_i$ joining $\nu_i$ and $\nu_{i+1}$, together with a point
$x_1\in\nu_1$, such that the circuit word $\mathsf c$ of Definition~\ref{def:wo-circuit}
satisfies: $M=D\mathsf c(x_1)$ has an eigenvalue $\zeta$ which is a root of unity. The number
$a=\dim_\C\ker(M-\zeta I)$ is its \emph{multiplicity}.
\item A \emph{configuration of type R} is given in Definition~\ref{def:wo-R}.
\end{enumerate}
For two rings the same definitions apply to the graph of Definition~\ref{def:wo-graph} and to
closed words.
\end{definition}

\begin{proposition}[chart for an excess of edges]\label{prop:wo-E}
Let $Z$ be a configuration of type E at the centre, let $V_{\mathrm{free}}$,
$V_{\mathrm{per}}$ be the sets of free and periodic vertices of\/ $\mathsf G(Z)$,
$v_{\mathrm{free}}=|V_{\mathrm{free}}|$, choose a representative $x_i^0$ of each vertex $i$,
and for each edge $z$ integers $a_z,b_z$ with $z=f^{a_z}(x^0_{t(z)})$,
$Sz=f^{b_z}(x^0_{h(z)})$, where $t(z),h(z)$ are the tail and the head \textup{(}they exist by
the definition of the classes\textup{)}. Then there are a neighbourhood $\hat U\times J$ of the
centre, discs $B_i$ about $x_i^0$, $i\in V_{\mathrm{free}}$, with $B=\prod_iB_i\subset
\R^{2v_{\mathrm{free}}}$ \textup{(}a point if\/ $v_{\mathrm{free}}=0$\textup{)}, the continued
periodic points $x_i(\hat F,E)$ of the $x^0_i$, $i\in V_{\mathrm{per}}$, and a route chart
\[
 \hat Q:\hat U\times B\times J\to\R^{2v_{\mathrm{free}}+1}
\]
of order $m=2v_{\mathrm{free}}$ with $2e$ value probes, with the following properties.
\begin{enumerate}[label=\textup{(\alph*)},leftmargin=*]
\item The components of\/ $\hat Q$ are $2v_{\mathrm{free}}+1$ of the $2e$ scalar components of
the edge rows
\begin{equation}\label{eq:wo-edge}
 R_z(\hat F,x,E)=S^{\mathsf G_z}_{\hat F,E}\bigl(f^{a_z}_{\hat F,E}(x_{t(z)})\bigr)-
 f^{b_z}_{\hat F,E}(x_{h(z)}),\qquad z\in Z,
\end{equation}
computed in a lift near $Sz$; here $\mathsf G_z$ is a meeting germ with base point $w_z$ as
in Lemma~\ref{lem:wo-germ}, chosen in the proof, $x=(x_i)_{i\in V_{\mathrm{free}}}\in B$,
and $x_i=x_i(\hat F,E)$ for $i\in V_{\mathrm{per}}$; $\hat Q(\mathsf eF_0,x^0,E_0)=0$.
\item \textup{(}Detection.\textup{)} If\/ $(\hat F,E)\in\hat U\times J$, $x\in B$, and there are
points $y_i$, $i\in V_{\mathrm{per}}$, in the discs of radius $r$ of
Lemma~\ref{lem:wo-classes}(c) with $f^{q_i}_{\hat F,E}(y_i)=y_i$ \textup{(}$q_i$ the minimal
period of\/ $x^0_i$\textup{)} such that all the edge equations hold with $x_i=y_i$ for
$i\in V_{\mathrm{per}}$, then $y_i=x_i(\hat F,E)$ and $\hat Q(\hat F,x,E)=0$.
\end{enumerate}
\end{proposition}

\begin{proof}
\emph{Germs and probes.} For each $z\in Z$ choose a meeting germ $\mathsf G_z$ with base point
$w_z$ (Lemma~\ref{lem:wo-germ}); the edges are distinct entries, so their meetings are distinct
points of\/ $\mathcal U$. Choose the probes one edge after the other: for the edge $z$ take the
two value probes of Lemma~\ref{lem:wo-letter} at $\mathsf G_z$, with $h$ linear such that
$\dvar S^{\mathsf G_z}(z)$ runs through two independent vectors, and with the germs
$\mathsf g_i$ the germs $\mathsf G_{z'}$, $z'\ne z$. Each choice shrinks the parameter balls of
the germs; a shrinking made later restricts the maps and therefore preserves the properties
obtained earlier. After all choices, along a probe at $\mathsf G_z$ the germs $\mathsf G_{z'}$,
$z'\ne z$, are unchanged, and the base entries remain in the discs of the shrunk germs
(Lemma~\ref{lem:wo-letter}). The chart is defined with the germs so obtained.

\emph{Domain and regularity.} Lemma~\ref{lem:wo-classes}(c) applies at the representatives
$x^0_i$ of the periodic vertices: the class of $x^0_i$ contains a point $y=f^j(x^0_i)$ of
$Z\cup S(Z)$, and $Df^{q_i}(x^0_i)$ is conjugate to $Df^{q_i}(y)$ by $Df^j(x^0_i)$, so
$Df^{q_i}(x^0_i)-I$ is invertible by Definition~\ref{def:wo-types}(i). So the continued
periodic points are defined and regular. By Lemma~\ref{lem:wo-frozen}, applied to the words
$Sf^{a_z}$ at $x^0_{t(z)}$ and
$f^{b_z}$ at $x^0_{h(z)}$, there are $\hat U\times J$ and discs $B_i$ on which the rows
\eqref{eq:wo-edge} are defined and regular, with values near $Sz$. At the centre they vanish
by the choice of the integers. Since $e>v_{\mathrm{free}}$, there are $2e\ge2v_{\mathrm{free}}
+2$ scalar components, and we select any $2v_{\mathrm{free}}+1$ of them. The locality of
\textup{(R1)} holds as in the paragraph \emph{Charts} of Section~\ref{ss:sl-move}: the rows are
built from the maps of finitely many germs and from the frozen step by compositions, local
inverses and implicit functions \textup{(}the continued periodic points\textup{)}, and these
maps depend on $\hat F$ only through its restriction to a set whose closure is a compact
subset of\/ $\T^n\times\mathcal U^\varrho$ \textup{(}Lemma~\ref{lem:sl-sides}(c),
Propositions~\ref{prop:pb-twist}(c), \ref{prop:pb-nested}(c) and \ref{sl-F3}\textup{)}; the
probes below vanish outside compact subsets of\/ $\T^n\times\mathcal U^\varrho$ by
\ref{wo-W3}.

\emph{Rank at the centre.} Along a probe at $\mathsf G_z$, with $x$ fixed: the frozen step is
not varied, hence neither are the continued periodic points; the germs of the other edges are
not varied; therefore $\dvar R_{z'}=0$ for $z'\ne z$ and $\dvar R_z=\dvar S^{\mathsf G_z}(z)$.
The $2e\times2e$ matrix of the variations of all
the scalar rows along these $2e$ probes is block diagonal with invertible $2\times2$ blocks.
Hence the selected rows are already onto $\R^{2v_{\mathrm{free}}+1}$ by the probes, and (R2)
holds at the centre. The first variations along the probes and $D_x\hat Q$ are continuous
(Lemma~\ref{lem:rc-regular}); by Lemma~\ref{lem:rc-shrink}, after shrinking
$\hat U\times B\times J$ the map $\hat Q$ with these probes is a route chart
(Definition~\ref{def:rc-chart}).

\emph{Detection.} If the $y_i$ are as stated and $r$ is the radius of
Lemma~\ref{lem:wo-classes}(c), then $y_i=x_i(\hat F,E)$ by the uniqueness there; so all the
edge rows vanish, and so does $\hat Q$.
\end{proof}

\subsection{Walks}\label{ss:wo-walks}

Let\/ $\mathsf w$ be admissible at $x$ and let its $S$-letters, in the order of reading, have
the entries $z_1,\dots,z_L$ and the signs $\eps_1,\dots,\eps_L$. The $t$-th $S$-letter
traverses the edge $z_t$ of\/ $\mathsf G(Z(\mathsf w,x))$ from the class of its input to the
class of its output, that is from tail to head if\/ $\eps_t=+$ and from head to tail if\/
$\eps_t=-$. The sequence $(z_t,\eps_t)_{t=1}^L$ is the \emph{walk} of\/ $(\mathsf w,x)$; its
vertices are $u_0=[x]$ and $u_t$, the class of the output of the $t$-th $S$-letter. The walk
has a \emph{reversal} at $t\in\{1,\dots,L-1\}$ if\/ $z_{t+1}=z_t$ and $\eps_{t+1}=-\eps_t$.
If\/ $\mathsf w$ is reduced, between the $t$-th and the $(t+1)$-th $S$-letter there is at most
one letter $f^{j_t}$; we put $j_t=0$ if there is none. Let $\iota_t$, $o_t$ be the input and the
output of the $t$-th $S$-letter; then $\iota_{t+1}=f^{j_t}(o_t)$. A word is \emph{cyclically
reduced} if it is reduced and, if it has at least two letters, its first and last letters
are neither $S^{\pm1},S^{\mp1}$ nor both powers of\/ $f$.

\begin{lemma}[reversals]\label{lem:wo-reversal}
Let\/ $\mathsf w$ be reduced. If the walk of\/ $(\mathsf w,x)$ has a reversal at $t$, then
$f^{j_t}(o_t)=o_t$ and $j_t\ne0$; hence $u_t$ is a periodic vertex and $j_t$ is a nonzero
multiple of the minimal period. In particular a walk has no reversal at a free vertex. If\/
$\mathsf w$ is cyclically reduced, $L\ge1$ and $\mathsf w(x)=x$, the same holds at the
junction: put $j_L=b_0+b_L$, where $f^{b_0}$ and $f^{b_L}$ are the letters before the first
and after the last $S$-letter \textup{(}$b_0$ or $b_L$ is $0$ if there is no such
letter\textup{)}; then $\iota_1=f^{j_L}(o_L)$, and if\/ $z_1=z_L$, $\eps_1=-\eps_L$, then
$f^{j_L}(o_L)=o_L$ and $j_L\ne0$.
\end{lemma}

\begin{proof}
If\/ $\eps_t=+$, then $o_t=Sz_t$ and the $(t+1)$-th letter, with the entry $z_t$ and the sign
$-$, has the input $Sz_t$; if\/ $\eps_t=-$, then $o_t=z_t$ and the next letter has the input
$z_t$. In both cases $\iota_{t+1}=o_t$, so $f^{j_t}(o_t)=o_t$. If\/ $j_t=0$, the letters
$S^{\eps_t}$, $S^{-\eps_t}$ are adjacent, and $\mathsf w$ is not reduced. So $j_t\ne0$, and
Lemma~\ref{lem:wo-classes}(a) gives the rest. At the junction,
$\iota_1=f^{b_0}(x)=f^{b_0}(\mathsf w(x))=f^{b_0+b_L}(o_L)$, and the same argument gives
$f^{j_L}(o_L)=o_L$. If\/ $j_L=0$, either $b_0=b_L=0$ and the first and last letters are
$S^{\eps_1},S^{-\eps_1}$, or $b_0=-b_L\ne0$ and both are powers of\/ $f$; both are excluded for
cyclically reduced words \textup{(}for $L=1$, $\eps_1=-\eps_1$ is impossible\textup{)}.
\end{proof}

In a component $K$ of\/ $\mathsf G(Z)$ which is a tree with a periodic vertex $p$ we use the
depth from $p$; in a tree without periodic vertex the depth from a chosen vertex; in a
component with one simple cycle the depth of Lemma~\ref{lem:wo-depth}(c). A step of a walk is
\emph{toward} if the depth decreases, \emph{away} if it increases, and \emph{level} if it
traverses an edge of the cycle. By Lemma~\ref{lem:wo-depth} every step is of one of these
kinds, and away and toward steps traverse an edge between a vertex and its parent.

\begin{lemma}[away steps]\label{lem:wo-away}
Assume that $Z(\mathsf w,x)$ has no excess and let\/ $\mathsf w$ be reduced. In the component
of the walk, a step which follows an away step is an away step.
\end{lemma}

\begin{proof}
An away step arrives at a vertex $a$ of positive depth through its parent edge. By
Lemma~\ref{lem:wo-structure} a vertex of positive depth is free: in a tree with a periodic
vertex $p$ the vertex $p$ has depth zero and is the only periodic vertex, and the other two
kinds of components have no periodic vertex. By Lemma~\ref{lem:wo-reversal} the next step is
not the reverse traversal of the parent edge. By Lemma~\ref{lem:wo-depth} all other edges at
$a$ lead to larger depth.
\end{proof}

\begin{definition}[circuit word]\label{def:wo-circuit}
Let $g_1,\dots,g_v$, $\nu_1,\dots,\nu_v$ be a simple cycle of\/ $\mathsf G(Z)$ with free
vertices, $g_i$ joining $\nu_i$ and $\nu_{i+1}$ \textup{(}$\nu_{v+1}=\nu_1$\textup{)}. For
$v\ge2$ let $T_i=S$ if the tail of\/ $g_i$ is $\nu_i$ and $T_i=S^{-1}$ otherwise; for $v=1$
let $T_1=S$. Let $\iota_i$, $o_i$ be the input and the output of\/ $T_i$ on the edge $g_i$
\textup{(}$g_i,Sg_i$ for $T_i=S$, and $Sg_i,g_i$ for $T_i=S^{-1}$\textup{)}. Given
$x_1\in\nu_1$, let $\gamma_0,\gamma_1,\dots,\gamma_v$ be the integers with
$f^{\gamma_0}(x_1)=\iota_1$, $f^{\gamma_i}(o_i)=\iota_{i+1}$ \textup{(}$1\le i<v$\textup{)},
$f^{\gamma_v}(o_v)=x_1$; they are unique since the vertices are free. The \emph{circuit word}
at $x_1$ is $\mathsf c=f^{\gamma_v}T_vf^{\gamma_{v-1}}\cdots T_2f^{\gamma_1}T_1f^{\gamma_0}$
\textup{(}letters $f^0$ omitted\textup{)}. It is admissible at $x_1$, $\mathsf c(x_1)=x_1$, and
its walk traverses each edge of the cycle exactly once.
\end{definition}

For a loop \textup{(}$v=1$\textup{)} a closed walk may traverse the edge by the letter
$S^{-1}$; the corresponding word $f^{\beta}S^{-1}f^{\alpha}$ is the inverse of the circuit
word, by the uniqueness of the exponents, it fixes the same point, and its derivative there
is the inverse matrix, which has an eigenvalue that is a root of unity if and only if the
derivative of the circuit word has one. In this sense the circuit word covers both
orientations of a loop.

\begin{lemma}[closed walks]\label{lem:wo-walks}
Let\/ $\mathsf w$ be a nontrivial reduced word, admissible at $x$, with $\mathsf w(x)=x$, and
assume that $Z(\mathsf w,x)$ has no excess.
\begin{enumerate}[label=\textup{(\alph*)},leftmargin=*]
\item If\/ $\mathsf w$ has no $S$-letter, then $\mathsf w=f^j$, $j\ne0$, and $x$ is periodic
with minimal period dividing $j$.
\item Otherwise let $K$ be the component of the walk in $\mathsf G(Z(\mathsf w,x))$. Exactly one
of the following holds.
\begin{enumerate}[label=\textup{(b\arabic*)},leftmargin=*]
\item $K$ is a tree with a periodic vertex, and $\mathsf w=\mathsf P^{-1}f^j\mathsf P$ as words,
where $\mathsf P$ is admissible at $x$, its walk is the path from $[x]$ to the periodic vertex
\textup{(}each of its edges used once\textup{)}, $y=\mathsf P(x)$ is periodic, and $j$ is a
nonzero multiple of its minimal period.
\item $K$ has no periodic vertex and exactly one simple cycle $C$, and
$\mathsf w=\mathsf P^{-1}\mathsf c^k\mathsf P$ as words, $k\ge1$, where $\mathsf P$ is
admissible
at $x$, its walk is the path from $[x]$ to its root \textup{(}each edge used once, no edge of\/
$C$\textup{)}, or $\mathsf P=f^b$ if\/ $[x]$ is a vertex of\/ $C$, and $\mathsf c$ is a circuit
word of\/ $C$ at $y=\mathsf P(x)$ in one of the two orientations.
\end{enumerate}
In both cases $D\mathsf w(x)=D\mathsf P(x)^{-1}KD\mathsf P(x)$ with $K=Df^j(y)$, respectively
$K=(D\mathsf c(y))^k$.
\item If\/ $\mathsf w$ is cyclically reduced, then either $\mathsf w=f^j$ at a periodic point as
in \textup{(a)}, or \textup{(b2)} holds with $\mathsf P=f^b$; that is, $\mathsf w$ is a power of
$f$ at a periodic point, or the conjugate by a power of\/ $f$ of a power of the circuit word of
the unique simple cycle of its component.
\end{enumerate}
\end{lemma}

The words ``$\mathsf w=\mathsf P^{-1}\mathsf Z\mathsf P$ as words'' mean that the
concatenation, after the replacement of adjacent powers $f^if^{i'}$ by $f^{i+i'}$ and the
omission of $f^0$, is the word $\mathsf w$; in particular the two words have the same values and
derivatives where $\mathsf w$ is admissible. The walks of the cases \textup{(b1)},
\textup{(b2)} and of Lemma~\ref{lem:wo-infinite} are shown in Figure~\ref{fig:walks}.

\input{figures/fig-walks}

\begin{proof}
(a) A nonempty reduced word without $S$-letters is one letter $f^j$, $j\ne0$, and $f^j(x)=x$.

(b) Let $L\ge1$ be the number of $S$-letters and write $\mathsf w=f^{b_L}T_Lf^{j_{L-1}}\cdots
T_1f^{b_0}$, $T_t=S^{\eps_t}$. Let $d_0$ be the depth of\/ $[x]$. By
Lemma~\ref{lem:wo-structure}
$K$ is a tree with exactly one periodic vertex, a tree without periodic vertex, or has no
periodic
vertex and exactly one simple cycle. The walk starts and ends at $[x]$.

\emph{Tree without periodic vertex.} Measure the depth from $[x]$. The first step is away, and
by Lemma~\ref{lem:wo-away} all steps are away, so the depth at the end is $L>0$; this is
impossible. \emph{Tree with the periodic vertex $p$.} By Lemma~\ref{lem:wo-away}, once an
away step occurs all later steps are away; so the walk consists of a segment of toward steps
followed by a segment of away steps. Along the first segment the depth decreases strictly,
along the second it increases strictly, and the walk begins and ends at depth $d_0$; hence both
segments are nonempty and have the same length. Let $a$ be the vertex where the away steps
begin. The toward steps go along parent edges, so they form the path from $[x]$ to $a$; the away
steps form a walk with strictly increasing depths, hence a path, from $a$ to $[x]$, which by
Lemma~\ref{lem:wo-depth}(a) is the first path reversed. So the first away step traverses the
edge of the last toward step in the opposite direction, a reversal at $a$; by
Lemma~\ref{lem:wo-reversal}, $a$ is periodic, $a=p$, and $d_0\ge1$. Thus $L=2d_0$ and the
$(L+1-s)$-th step traverses $z_s$ in the opposite direction, $1\le s\le d_0$.
The positions are exact: the $(L+1-s)$-th letter has the input $o_s$ and the output $\iota_s$.
For $1\le s<d_0$ the vertex $u_s$ is free, the output of the $(L-s)$-th letter is
$\iota_{s+1}=f^{j_s}(o_s)$, and $f^{j_{L-s}}(\iota_{s+1})=o_s$; hence
$f^{j_{L-s}+j_s}(o_s)=o_s$ and $j_{L-s}=-j_s$. Similarly
$f^{b_L}(\iota_1)=\mathsf w(x)=x$ and $\iota_1=f^{b_0}(x)$ give $b_L=-b_0$, since $[x]$ is
free. Put $\mathsf P=T_{d_0}f^{j_{d_0-1}}\cdots T_1f^{b_0}$ and $y=\mathsf P(x)=o_{d_0}$; then
$\mathsf w=\mathsf P^{-1}f^{j_{d_0}}\mathsf P$ as words, the step $d_0+1$ is a reversal at $p$,
and by Lemma~\ref{lem:wo-reversal} $j_{d_0}$ is a nonzero multiple of the period of\/ $y$.

\emph{One cycle.} By Lemma~\ref{lem:wo-away}, once an away step occurs all later steps are away
and the depth increases strictly until the end. If an away step occurred before the walk reached
depth zero, the steps before it would be toward steps forming the path from $[x]$ to a vertex
$a$ of positive depth, and the away steps would form the reversed path from $a$ to $[x]$, as in
the tree case; the first away step would be a reversal at the free vertex $a$, which is
excluded. So the walk begins with $d_0$ toward steps along the path from $[x]$ to its root $c$.
Then come level steps, and then possibly away steps; the away steps stay in the tree of the
vertex of\/ $C$ where they begin and form a path ending at $[x]$, so this vertex is $c$ and the
away steps form the path from $c$ to $[x]$. If\/ $d_0=0$, there are no away steps at all,
since they would end at positive depth. Level
steps traverse edges of\/ $C$; by Lemma~\ref{lem:wo-reversal} two consecutive level steps are
not
a reversal, so, $C$ having exactly two edge ends at each of its vertices
\textup{(}one loop if\/ $|C|=1$\textup{)}, consecutive level steps go around $C$ in the same
orientation, and since the level steps begin and end at $c$, their number is $kc$ for some
$k\ge0$, $c=|C|$. If\/ $d_0\ge1$ and $k=0$, the last toward step and the first away step would
traverse the same edge at $c$ in opposite directions, a reversal at a free vertex; and if\/
$d_0=0$, then $k\ge1$ because $L\ge1$. So $k\ge1$ and $L=2d_0+kc$. As in the tree case,
$j_{L-s}=-j_s$ for $1\le s<d_0$ and, if $d_0\ge1$, $b_L=-b_0$, and with
$\mathsf P=T_{d_0}f^{j_{d_0-1}}\cdots T_1f^{b_0}$ \textup{(}$\mathsf P=f^{b_0}$ if\/
$d_0=0$\textup{)} we get $\mathsf w=\mathsf P^{-1}\mathsf Z\mathsf P$ as words, where
$\mathsf Z=f^{\beta}T_{d_0+kc}f^{j_{d_0+kc-1}}\cdots T_{d_0+1}f^{\alpha}$ with
$\alpha=j_{d_0}$, $\beta=j_{d_0+kc}$ if\/ $d_0\ge1$ and $\alpha=0$, $\beta=b_0+b_L$ if\/
$d_0=0$.
Put $y=\mathsf P(x)$. Since $\mathsf w(x)=x$ and $\mathsf P$ is injective on its admissible set,
$\mathsf Z(y)=y$. The level steps repeat with period $c$ in $(z_t,\eps_t)$, and so do the exact
inputs and outputs; for $1\le t<kc$ with $c\nmid t$ the exponent $j_{d_0+t}$ is determined by
the output of one level step and the input of the next at a free vertex, so
$j_{d_0+t+c}=j_{d_0+t}$. For $t=mc$, $1\le m<k$, let $o$ be the output of the last level step
of a round; then $f^{j_{d_0+mc}}(o)=\iota_{d_0+1}=f^{\alpha}(y)=f^{\alpha+\beta}(o)$, the last
equality because $f^{\beta}(o)=\mathsf Z(y)=y$; hence $j_{d_0+mc}=\alpha+\beta$. Therefore
$\mathsf Z=\mathsf c^k$ as words, with $\mathsf c=f^{\beta}T_{d_0+c}\cdots T_{d_0+1}f^{\alpha}$,
and $\mathsf c(y)=f^\beta(o)=y$; $\mathsf c$ is admissible at $y$, its walk is one round of\/
$C$, and its exponents are those of Definition~\ref{def:wo-circuit} by uniqueness. The formula
for $D\mathsf w(x)$ is the chain rule, using $\mathsf Z(y)=y$, respectively $f^j(y)=y$.

(c) In case (b1), and in case (b2) with $d_0\ge1$, the first letter of\/ $\mathsf w$ is
$f^{b_0}$ or $T_1$ and the last is $f^{-b_0}$ or $T_1^{-1}$, so $\mathsf w$ is not cyclically
reduced.
\end{proof}

\begin{lemma}[infinite walks]\label{lem:wo-infinite}
Let\/ $\mathsf D$ be a cyclically reduced word whose first letter is $S$ or $S^{-1}$, let
$\mathsf D(x)=x$, let all the powers $\mathsf D^k$ be admissible at $x'\ne x$ with
$\mathsf D^k(x')\to x$, and let $Z_\infty$ be the set of the entries of the infinite word
$\mathsf D^\infty=\cdots\mathsf D\mathsf D$ read at $x'$. If\/ $Z_\infty$ has no excess, then
infinitely many entries of\/ $Z_\infty$ have exactly one use in $\mathsf D^\infty$ at $x'$. In
particular, for every finite set $Z_0$ there is an entry $z_*\in Z_\infty\setminus Z_0$ with
exactly one use in $\mathsf D^\infty$ at $x'$.
\end{lemma}

\begin{proof}
The infinite word $\mathsf D^\infty$ is reduced, because $\mathsf D$ is cyclically reduced:
at the junction of two copies the letters are the last and the first letter of\/ $\mathsf D$.
So Lemma~\ref{lem:wo-reversal}, and hence Lemma~\ref{lem:wo-away}, apply to its walk.

\emph{Infinitely many edges.} The point $\mathsf D^k(x')$ is the input of the first $S$-letter
of the $(k+1)$-th copy, hence belongs to $Z_\infty\cup S(Z_\infty)$. If\/ $Z_\infty$ were
finite, the convergent sequence $\mathsf D^k(x')$ would take finitely many values, hence be
eventually equal to $x$; then $\mathsf D^k(x')=x=\mathsf D^k(x)$ for some $k$, and since
$\mathsf D^k$ is injective on its admissible set \textup{(}Lemma~\ref{lem:wd-adm}\textup{)},
$x'=x$, a contradiction. So the walk uses infinitely many edges, all in one component $K$.

\emph{Structure.} By Lemma~\ref{lem:wo-structure}, $K$ is a tree with one periodic vertex, a
tree without periodic vertex, or has exactly one simple cycle $C$ and no periodic vertex. In a
tree without periodic vertex measure the depth from the first vertex: all steps are away
(Lemma~\ref{lem:wo-away}), the depths strictly increase, and every edge is used once. In a tree
with a periodic vertex the walk consists of an initial segment of toward steps and then, from
the first away step on (there is one, since the toward steps stop at the latest at depth zero),
of away steps only. In each segment the depths are strictly monotone, so each edge is used at
most once in each segment; an edge whose larger end has depth greater than $d_0$, the depth of
the first vertex, is used only in the away segment, hence at most once. In a component with
one cycle the walk consists of toward steps, then level steps, then possibly away steps. If
there were no away step, the walk would use only the finitely many edges of the path to the
root and of\/ $C$, which is excluded. So from some step on all steps are away, and as before
every edge whose larger end has depth greater than $d_0$ is used at most once. In all cases
the away segment is infinite, its depths strictly increase, and it uses infinitely many edges
whose larger end has depth greater than $d_0$, each exactly once.
\end{proof}

\subsection{A root of unity on a cycle}\label{ss:wo-C}

For a complex number $\zeta$ and a real $2\times2$ matrix $A$ let
\begin{equation}\label{eq:wo-poly}
 P_j(A)=\frac{d^j}{dt^j}\det\bigl(e^{tJ}A-\zeta I\bigr)\Big|_{t=0},\qquad j\ge0 .
\end{equation}
These are the polynomials of Lemma~\ref{lem:pv-poly}, with the same matrix $J$, for $2\times2$
matrices instead of matrices of size $2n-2$; the proof given there applies to every even size.
For completeness we give the short direct proof in the case needed here.

\begin{lemma}[the polynomials $P_j$]\label{lem:wo-poly}
\begin{enumerate}[label=\textup{(\alph*)},leftmargin=*]
\item $P_j(A)$ is a polynomial in the entries of\/ $A$ with complex coefficients.
\item If\/ $\dim_\C\ker(A-\zeta I)\ge a\ge1$, then $P_j(A)=0$ for $0\le j<a$.
\item Let $M$ be a real $2\times2$ matrix with $\det M=1$, let $\zeta$ be a root of unity
which is an eigenvalue of\/ $M$, and $a=\dim_\C\ker(M-\zeta I)$. Then $P_a(M)\ne0$.
\item In the situation of \textup{(c)}, for every $C^1$ curve $u\mapsto M(u)$ of real matrices
with $M(0)=M$ and $M'(0)=JM$, $\frac d{du}P_{a-1}(M(u))|_{u=0}=P_a(M)$. Hence the real or the
imaginary part of\/ $P_{a-1}$ has a nonzero derivative along such a curve.
\end{enumerate}
\end{lemma}

\begin{proof}
For a $2\times2$ matrix $B$, $\det(B-\zeta I)=\det B-\zeta\operatorname{tr}B+\zeta^2$. Since
$e^{tJ}=\cos t\,I+\sin t\,J$ and $\det e^{tJ}=1$,
\[
 g(t)=\det(e^{tJ}A-\zeta I)=\det A-\zeta\bigl(\cos t\operatorname{tr}A+\sin t
 \operatorname{tr}(JA)\bigr)+\zeta^2 .
\]
(a) Hence $P_0(A)=\det(A-\zeta I)$ and $P_j(A)=-\zeta(\cos^{(j)}(0)\operatorname{tr}A+
\sin^{(j)}(0)\operatorname{tr}(JA))$ for $j\ge1$. (b) If\/ $a\ge1$, $P_0(A)=0$. If\/ $a=2$, then
$A=\zeta I$, so $\zeta$ is real and $P_1(A)=-\zeta\operatorname{tr}(JA)=-\zeta^2
\operatorname{tr}J=0$. (c) If\/ $a=2$, then $M=\zeta I$, $\zeta^2=\det M=1$ and
$P_2(M)=\zeta\operatorname{tr}M=2\zeta^2=2$. Let $a=1$; then
$P_1(M)=-\zeta\operatorname{tr}(JM)$
and $\operatorname{tr}(JM)=m_{12}-m_{21}$. If\/ $\zeta\notin\R$, the eigenvalues of\/ $M$ are
not
real, so $M$ is not symmetric and $m_{12}\ne m_{21}$. If\/ $\zeta\in\R$, then $\zeta=\pm1$, both
eigenvalues equal $\zeta$ \textup{(}their product is $1$\textup{)}, and $N=M-\zeta I\ne0$ is
nilpotent, with $\operatorname{tr}N=0$, $\det N=0$, i.e. $n_{22}=-n_{11}$ and
$n_{12}n_{21}=-n_{11}^2$; if\/ $n_{12}=n_{21}$, then $n_{12}^2=-n_{11}^2$, so $N=0$. Hence
$\operatorname{tr}(JM)=\operatorname{tr}(JN)=n_{12}-n_{21}\ne0$. (d) Put $G(t)=\det(e^{tJ}M-
\zeta I)$. Then $P_{a-1}(e^{uJ}M)=G^{(a-1)}(u)$, whose derivative at $u=0$ is
$G^{(a)}(0)=P_a(M)$. Since $P_{a-1}$ is a polynomial, its derivative along a $C^1$ curve depends
only on the tangent vector, and $e^{uJ}M$ has the tangent $JM$ at $u=0$.
\end{proof}

\begin{proposition}[chart for a cycle]\label{prop:wo-C}
Let\/ $(Z,x_1^0)$ be a configuration of type C at the centre, with the cycle
$g_1,\dots,g_v$, $\nu_1,\dots,\nu_v$, the root of unity $\zeta$ and the multiplicity $a$.
Choose representatives $x^0_i\in\nu_i$ \textup{(}$x^0_1$ the given point\textup{)}, integers
$a_i,b_i$ with $g_i=f^{a_i}(x^0_{t(i)})$, $Sg_i=f^{b_i}(x^0_{h(i)})$, and let\/ $\mathsf c$ be
the circuit word at $x^0_1$, written as in Definition~\ref{def:wo-circuit} with integers
$\gamma_i$ fixed at the centre. Then there are a neighbourhood $\hat U\times J$ of the centre,
discs $B_i\ni x^0_i$, $B=\prod_iB_i\subset\R^{2v}$, and a route chart
$\hat Q:\hat U\times B\times J\to\R^{2v+1}$ of order $m=2v$ with $2v$ value probes and one
derivative probe, with the following properties.
\begin{enumerate}[label=\textup{(\alph*)},leftmargin=*]
\item Its components are the $2v$ components of the edge rows $R_{g_i}$ of
\eqref{eq:wo-edge}, $1\le i\le v$, and one of
\[
 \re P_{a-1}\bigl(M(\hat F,E,x_1)\bigr),\qquad\im P_{a-1}\bigl(M(\hat F,E,x_1)\bigr),\qquad
 M(\hat F,E,x_1)=D\mathsf c_{\hat F,E}(x_1),
\]
where $\mathsf c_{\hat F,E}$ is the frozen circuit word (Lemma~\ref{lem:wo-frozen}), the
edge rows and $\mathsf c$ being computed with the germs $\mathsf G_{g_i}$ chosen in the proof
\textup{(}standard assignment\textup{)}; the
derivative is taken in the coordinates of the ring at $x_1$ and at\/ $\mathsf c_{\hat
F,E}(x_1)$,
also when $\mathsf c_{\hat F,E}(x_1)\ne x_1$. $\hat Q(\mathsf eF_0,x^0,E_0)=0$.
\item \textup{(}Detection.\textup{)} If\/ $(\hat F,E)\in\hat U\times J$, $x\in B$, all the
edge rows vanish, and $M(\hat F,E,x_1)$ has the eigenvalue $\zeta$ with
$\dim_\C\ker(M(\hat F,E,x_1)-\zeta I)\ge a$, then $\hat Q(\hat F,x,E)=0$. If the edge rows
vanish, then $\mathsf c_{\hat F,E}(x_1)=x_1$.
\end{enumerate}
\end{proposition}

\begin{proof}
\emph{Domain, regularity, value at the centre.} By Lemma~\ref{lem:wo-frozen} the edge rows and
$\mathsf c_{\hat F,E}$ with its derivative are defined and regular on a neighbourhood; the
component of\/ $P_{a-1}$ is a polynomial in the entries of\/ $M$, hence regular. At the centre
the edge rows vanish, $M=D\mathsf c(x^0_1)$, and $P_{a-1}(M)=0$ by Lemma~\ref{lem:wo-poly}(b).
Locality is as in Proposition~\ref{prop:wo-E}.

\emph{The closing.} The exponents of\/ $\mathsf c$ are, by uniqueness at free vertices,
$\gamma_0=\alpha_1$, $\gamma_i=\alpha_{i+1}-\beta_i$, $\gamma_v=-\beta_v$, where
$(\alpha_i,\beta_i)=(a_i,b_i)$ if\/ $T_i=S$ and $(\alpha_i,\beta_i)=(b_i,a_i)$ if\/
$T_i=S^{-1}$.
If all edge rows vanish at $(\hat F,E,x)$, then by induction the input of the $i$-th
$S$-letter of\/ $\mathsf c_{\hat F,E}$ at $x_1$ is $f^{\alpha_i}_{\hat F,E}(x_{\nu_i})$ and its
output is $f^{\beta_i}_{\hat F,E}(x_{\nu_{i+1}})$ (the iterates being defined near the centre
positions), and so $\mathsf c_{\hat F,E}(x_1)=f^{-\beta_v}_{\hat F,E}
(f^{\beta_v}_{\hat F,E}(x_1))=x_1$.

\emph{Rank at the centre.} Choose germs and probes as in Proposition~\ref{prop:wo-E}: two value
probes at each germ $\mathsf G_{g_i}$, and in addition one derivative probe at
$\mathsf G_{g_1}$, with the matrix $\mathfrak m$ of Lemma~\ref{lem:wo-word-var}
\textup{(}$\mathfrak m=\mathfrak l$ if\/ $T_1=S$ and $\mathfrak m=\mathfrak l'$ if\/
$T_1=S^{-1}$; both are arbitrary in $\mathfrak{sl}_2$ by Lemma~\ref{lem:wo-letter}\textup{)}
chosen below, all with the other germs
$\mathsf G_{g_{i'}}$ as the $\mathsf g$'s of Lemma~\ref{lem:wo-letter}, and the chart defined
with the germs after all shrinkings. The value probes give rank $2v$ on the edge rows. Along the
derivative probe, with $x$ fixed, the edge rows are not varied: the germs of\/ $g_2,\dots,g_v$
and the step are not varied and $\dvar S^{\mathsf G_{g_1}}(g_1)=0$. The edge $g_1$ has exactly
one use in
$(\mathsf c,x_1^0)$, so by Lemma~\ref{lem:wo-word-var} the positions are not varied and
$\dvar M=D\mathsf c^{>}\,\mathfrak m\,DT\,D\mathsf c^{<}=(D\mathsf c^{>}\,\mathfrak m\,
(D\mathsf c^{>})^{-1})M$, with the matrices taken at the positions of the centre. Choose
$\mathfrak m=(D\mathsf c^{>})^{-1}J\,D\mathsf c^{>}$, which is traceless; then $\dvar M=JM$,
and
by Lemma~\ref{lem:wo-poly}(c), (d) \textup{(}$\det M=1$ at the centre, because $f$ and $S$
preserve $\omega$\textup{)} the variation of\/ $P_{a-1}(M)$ is $P_a(M)\ne0$. We select the real
or the
imaginary part of\/ $P_{a-1}$ according to which part of\/ $P_a(M)$ is nonzero. The matrix of
the
variations of the $2v+1$ rows along the $2v+1$ probes is block triangular, with the invertible
$2v\times2v$ block of the value probes on the edge rows, zeros in the edge rows of the last
column and a nonzero last entry. So (R2) holds at the centre, and by Lemma~\ref{lem:rc-shrink}
on a neighbourhood.

\emph{Detection.} If\/ $\dim_\C\ker(M-\zeta I)\ge a$, then $P_{a-1}(M)=0$ by
Lemma~\ref{lem:wo-poly}(b), so both parts vanish; together with the edge rows, $\hat Q=0$.
\end{proof}

\subsection{Infinite repetition}\label{ss:wo-R}

\begin{lemma}[the local stable curve with parameters]\label{lem:wo-stable}
Let $\hat U_0\times J_0$ be a neighbourhood of the centre, $\mathcal B_0\subset\R^2$ open, and
$\mathsf D:\hat U_0\times J_0\times\mathcal B_0\to\R^2$ a regular map whose derivative
$D_y\mathsf D$ is regular. Let $x_0\in\mathcal B_0$ be a hyperbolic fixed point of\/
$\mathsf D_0=\mathsf D(\mathsf eF_0,E_0,\cdot)$, with real eigenvalues $|\lambda_s|<1<
|\lambda_u|$ of\/ $D\mathsf D_0(x_0)$, and let $\xi=(\xi_s,\xi_u)=L(y-x_0)$ be linear
coordinates in which $D\mathsf D_0(x_0)=\diag(\lambda_s,\lambda_u)$; put
$|\xi|=\max(|\xi_s|,|\xi_u|)$ and $B_r=\{|\xi|\le r\}$. For every $r_0>0$ there are
$r_*\in(0,r_0]$ with $B_{2r_*}\subset\mathcal B_0$, a neighbourhood $\hat U\times J$ of the
centre and a regular function $H:\hat U\times J\times\Int B_{2r_*}\to\R$ with
$\partial_{\xi_u}H=1$, such that:
\begin{enumerate}[label=\textup{(\alph*)},leftmargin=*]
\item if\/ $(\hat F,E)\in\hat U\times J$, $y\in B_{r_*}$, and $\mathsf D^k_{\hat F,E}(y)$ is
defined and lies in $B_{r_*}$ for all $k\ge0$, then $H(\hat F,E,y)=0$;
\item $H(\hat F,E,\cdot)$ depends only on the restriction of\/ $\mathsf D_{\hat F,E}$ to
$B_{2r_*}$.
\end{enumerate}
\end{lemma}

\begin{proof}
Write $\Lambda=\diag(\lambda_s,\lambda_u)$, $\theta=\max(|\lambda_s|,|\lambda_u|^{-1})<1$, and
in the coordinates $\xi$
\[
 \hat{\mathsf D}_{\hat F,E}(\xi)=\Lambda\xi+R_{\hat F,E}(\xi),\qquad
 R_{\hat F,E}(\xi)=L\bigl(\mathsf D_{\hat F,E}(x_0+L^{-1}\xi)-x_0\bigr)-\Lambda\xi .
\]
Let $\eta=(1-\theta)/26$. Since $R_{\mathsf eF_0,E_0}(0)=0$ and $D_\xi R_{\mathsf
eF_0,E_0}(0)=0$,
and $D_\xi R$ is continuous (Lemma~\ref{lem:rc-regular}), there is $r_*\in(0,r_0]$ with
$B_{2r_*}\subset L(\mathcal B_0-x_0)$ \textup{(}we identify $B_r$ with its preimage\textup{)}
and $\|D_\xi R_{\mathsf eF_0,E_0}\|<\eta$ on $B_{2r_*}$, the operator norm being taken for
$|\cdot|$; by continuity and the compactness of\/ $B_{2r_*}$ there is a neighbourhood
$\hat U\times J$ of the centre on which $\|D_\xi R_{\hat F,E}\|\le\eta$ on $B_{2r_*}$ and
$|R_{\hat F,E}(0)|\le\eta r_*$. Then $|R_{\hat F,E}|\le3\eta r_*$ on $B_{2r_*}$. Let
$\chi:\R\to[0,1]$ be $C^\infty$, $\chi=1$ on $[-1,1]$, $\chi=0$ outside $[-2,2]$, $|\chi'|\le2$,
and $\chi_{r_*}(\xi)=\chi(\xi_s/r_*)\chi(\xi_u/r_*)$. The function $\tilde R=
\chi_{r_*} R$, extended by zero, is $C^1$ on $\R^2$ with
$\|D\tilde R\|\le\eta+3\eta r_*\cdot4/r_*=13\eta=(1-\theta)/2$; it equals $R$ on
$B_{r_*}$ and depends only on $R$ on $B_{2r_*}$.

Let $X$ be the Banach space of bounded sequences $\mathsf z=(\xi_n)_{n\ge0}$ in $\R^2$ with
$\|\mathsf z\|=\sup_n|\xi_n|$. For a parameter $\varpi=(\hat F,E)$ and $\sigma\in\R$ define
$T(\varpi,\sigma,\mathsf z)\in X$ by
\[
 T_n=\Bigl(\lambda_s^n\sigma+\sum_{0\le i<n}\lambda_s^{n-1-i}\tilde R_s(\xi_i),\
 -\sum_{i\ge n}\lambda_u^{n-1-i}\tilde R_u(\xi_i)\Bigr),
\]
$\tilde R=(\tilde R_s,\tilde R_u)$ computed at $\varpi$. Since
$\sum_{m\ge0}|\lambda_s|^m\le(1-\theta)^{-1}$ and $\sum_{m\ge1}|\lambda_u|^{-m}\le
(1-\theta)^{-1}$, $T$ maps $X$ into $X$ and $\|T(\varpi,\sigma,\mathsf z)-T(\varpi,\sigma,
\mathsf z')\|\le\frac12\|\mathsf z-\mathsf z'\|$. Let $\mathsf z^*(\varpi,\sigma)$ be its unique
fixed point and $\xi_u^*(\varpi,\sigma)$ the second component of its term with index $0$; put
\[
 H(\varpi,y)=\xi_u-\xi_u^*(\varpi,\xi_s),\qquad\xi=L(y-x_0)\in\Int B_{2r_*} .
\]
(a) Let $y\in B_{r_*}$ with all iterates in $B_{r_*}$, and let $\xi_n$ be the coordinates of
$\mathsf D^n_\varpi(y)$. As $\chi_{r_*}=1$ on $B_{r_*}$, $\xi_{n+1}=\Lambda\xi_n+
\tilde R(\xi_n)$. The first components give the first component of\/ $T_n$ with
$\sigma=\xi_{0,s}$ by induction. For the second, $\xi_{n,u}=\lambda_u^{-l}\xi_{n+l,u}-
\sum_{i=n}^{n+l-1}\lambda_u^{n-1-i}\tilde R_u(\xi_i)$ for $l\ge1$, and letting $l\to\infty$
\textup{(}the sequence is bounded\textup{)} we get the second component of\/ $T_n$. So
$(\xi_n)=\mathsf z^*(\varpi,\xi_{0,s})$, and $H(\varpi,y)=0$. (b) holds because $\tilde R$
depends only on $\mathsf D_\varpi$ on $B_{2r_*}$.

\emph{Regularity.} Let $\gamma:G\to\hat U$ be a $C^\infty$ map, $G\subset\R^l$ open, and put
$\varpi=(\gamma(e),E)$, $p=(e,E)$. By the regularity of\/ $\mathsf D$ and $D_y\mathsf D$, the
map
$(p,\xi)\mapsto\tilde R(\gamma(e),E,\xi)$ is $C^1$ on $G\times J\times\R^2$, and for every
compact $K\subset G\times J$ it and its derivative are uniformly continuous on $K\times\R^2$
(they vanish for $|\xi|\ge2r_*$). Hence the map $(p,\mathsf z)\mapsto(\tilde R(\gamma(e),E,
\xi_n))_{n\ge0}$ of\/ $(G\times J)\times X$ into $X$ is $C^1$, with derivative
$(\pi,\mathsf h)\mapsto(\partial_p\tilde R\,\pi+D_\xi\tilde R\,h_n)_n$: by the mean value
theorem the remainder is bounded by $\omega_K(|\pi|+\|\mathsf h\|)\,(|\pi|+\|\mathsf h\|)$
uniformly in $n$, $\omega_K$ a modulus of continuity of the derivative on $K\times\R^2$, and the
derivative is continuous in the operator norm for the same reason. The maps
$\sigma\mapsto(\lambda_s^n\sigma,0)_n$ and $(\mathsf r_n)_n\mapsto(\sum_{i<n}\lambda_s^{n-1-i}
\mathsf r_{i,s},-\sum_{i\ge n}\lambda_u^{n-1-i}\mathsf r_{i,u})_n$ are bounded linear maps into
$X$. So $(p,\sigma,\mathsf z)\mapsto\mathsf z-T$ is $C^1$, and its derivative in $\mathsf z$,
$I-D_{\mathsf z}T$ with $\|D_{\mathsf z}T\|\le\frac12$, is invertible. By the implicit function
theorem in Banach spaces \cite[Chapter~I, \S5]{Lang99} the fixed point $\mathsf z^*$, which is
unique, is a $C^1$ function of\/ $(p,\sigma)$. Hence $(e,E,y)\mapsto H(\gamma(e),E,y)$ is $C^1$,
that is, $H$ is regular, and $\partial_{\xi_u}H=1$.
\end{proof}

Lemma~\ref{lem:pv-disc}(c) gives the same conclusion, with $H=\xi_u-h(\xi_s)$, if\/
$\mathsf D$ is $2$-regular. The frozen words are regular together with their space derivatives
\textup{(}Lemma~\ref{lem:wo-frozen}\textup{)}, but \ref{wo-W1}, \ref{wo-W2} do not assert
$2$-regularity; this is why we gave the proof under the weaker hypothesis.

\begin{definition}[configuration of type R]\label{def:wo-R}
A \emph{configuration of type R} at the centre consists of nontrivial reduced words\/
$\mathsf D$, $\mathsf U$ and points $x\ne x'$ such that $\mathsf D$ is admissible at $x$,
$\mathsf D(x)=x$ and $x$ is a hyperbolic fixed point of\/ $\mathsf D$ \textup{(}no eigenvalue
of\/
$D\mathsf D(x)$ has absolute value one\textup{)}; $\mathsf U$ is admissible at $x'$,
$\mathsf U(x')=x'$ and $1$ is not an eigenvalue of\/ $D\mathsf U(x')$; all powers $\mathsf D^k$
are admissible at $x'$ and $\mathsf D^k(x')\to x$; and one of the following holds.
\begin{enumerate}[label=\textup{(R\alph*)},leftmargin=*]
\item\label{wo-Ra} There is an entry $z_*$ with exactly one use in the infinite word
$\mathsf D^\infty$ read at $x'$ which is not an entry of\/ $(\mathsf D,x)$ nor of\/
$(\mathsf U,x')$.
\item\label{wo-Rb} $\mathsf D=f^j$, $j\ne0$, and there is an entry $z_*$ of\/ $(\mathsf U,x')$
for which the matrix
\[
 \Lambda(z_*)=\sum_{l=1}^rD\mathsf U^{>}_{t_l}(o_{t_l})\,E_{t_l}
\]
of\/ \eqref{eq:wo-word-var}, the sum over the uses $t_1,\dots,t_r$ of\/ $z_*$ in
$(\mathsf U,x')$, is invertible.
\end{enumerate}
For two rings, $\mathsf D$ and $\mathsf U$ are closed on the ring of\/ $x$ and $x'$.
\end{definition}

The matrix $\Lambda(z_*)$ has the following meaning, by the chain rule as in
Lemma~\ref{lem:wo-word-var}: if\/ $S_\tau$ is a $C^1$ family of maps near $z_*$ with $S_0=S$
and $\partial_\tau S_\tau(z_*)=s$, and $\mathsf U_\tau$ is computed with $S_\tau$
\textup{(}respectively $S_\tau^{-1}$\textup{)} at all the uses of\/ $z_*$, then
$\partial_\tau\mathsf U_\tau(x')|_{\tau=0}=\Lambda(z_*)s$.

\begin{proposition}[chart for an infinite repetition]\label{prop:wo-R}
Let\/ $(\mathsf D,\mathsf U,x_0,x'_0)$ be a configuration of type R at the centre. Then there
are an integer $N\ge1$, a box $B_{r_*}$ about $x_0$ as in Lemma~\ref{lem:wo-stable} with the
function $H$, a neighbourhood $\hat U\times J$ of the centre, discs $B\ni x_0$, $B'\ni x_0'$,
and a route chart of order $4$
\[
 \hat Q(\hat F,(x,x'),E)=\Bigl(\mathsf D_{\hat F,E}(x)-x,\ \mathsf U_{\hat F,E}(x')-x',\
 H\bigl(\hat F,E,\mathsf E_{N,\hat F,E}(x')\bigr)\Bigr)\in\R^5 ,
\]
$(\hat F,(x,x'),E)\in\hat U\times(B\times B')\times J$, with two probes, where
$\mathsf D_{\hat F,E}$, $\mathsf U_{\hat F,E}$ and $\mathsf E_{N,\hat F,E}$ are the frozen
words \textup{(}Lemma~\ref{lem:wo-frozen}\textup{)} of\/ $(\mathsf D,x_0)$, $(\mathsf U,x'_0)$
and $(\mathsf D^N,x'_0)$ with the germ assignments fixed in the proof: in case \ref{wo-Ra} the
word $\mathsf D$ near $x_0$ is computed with the \emph{limit germs} $\mathsf G_1,\dots,
\mathsf G_l$ at the limit entries, $\mathsf U$ with the germs of step (iv), and
$\mathsf E_N$ with the germs of step (iv) \textup{(}and $\mathsf G_*$ at the use of
$z_*$\textup{)} in the copies with number $k<K_0$ and with the limit germs in the copies
$K_0\le k\le N$; in case \ref{wo-Rb}, $\mathsf D=f^j$ and $\mathsf E_N=f^{jN}$ involve no germ
and
$\mathsf U$ is computed with the standard assignment. These words have the following
properties.
\begin{enumerate}[label=\textup{(\alph*)},leftmargin=*]
\item $\hat Q(\mathsf eF_0,(x_0,x_0'),E_0)=0$, and the points $\mathsf D^{N+k}(x_0')$, $k\ge0$,
lie in the interior of $B_{r_*}$.
\item \textup{(}Detection.\textup{)} If\/ $(\hat F,E)\in\hat U\times J$, $x\in B$, $x'\in B'$,
$\mathsf D_{\hat F,E}(x)=x$, $\mathsf U_{\hat F,E}(x')=x'$, and all the points
$\mathsf D^k_{\hat F,E}(\mathsf E_{N,\hat F,E}(x'))$, $k\ge0$, are defined and lie in
$B_{r_*}$ \textup{(}$\mathsf D_{\hat F,E}$ the frozen word near $x_0$ with the limit germs, in
case \ref{wo-Ra}\textup{)}, then $\hat Q(\hat F,(x,x'),E)=0$.
\end{enumerate}
\end{proposition}

\input{figures/fig-repetition}

\begin{proof}
\emph{Germs and probes in case \ref{wo-Rb}.} Take the standard assignment for
$(\mathsf U,x'_0)$, with a germ $\mathsf G_*$ at $w_{z_*}$ and germs $\mathsf g_i$ at the
meetings of the other entries, and two value probes of Lemma~\ref{lem:wo-letter} at $\mathsf
G_*$
with these $\mathsf g_i$ \textup{(}and any $\mathcal N_0$\textup{)}, for which
$\dvar S^{\mathsf G_*}(z_*)$ runs through two independent vectors; the germs are shrunk as
in Lemma~\ref{lem:wo-letter}.

\emph{Germs and probes in case \ref{wo-Ra}.} The choices are made in the following order \textup{(}Figure~\ref{fig:repetition}\textup{)}.

(i) Let $w_*=w_{z_*}$ and let $\zeta_1,\dots,\zeta_l$ be the distinct entries of\/
$(\mathsf D,x_0)$, the \emph{limit entries}. As $z_*$ is not a limit entry, $w_*$ differs from
the meetings $w_{\zeta_i}$, and by \ref{wo-W4} the point $\Xi_0(w_*)$ does not lie in the
compact set $\Gamma=\bigcup_i\Xi_0(\{\Phi^t_0(w_{\zeta_i}):|t|\le\tau_{\max}\})$. Choose a ball
$\mathcal N_0$ about $\Xi_0(w_*)$ whose closure does not meet $\Gamma$.

(ii) For each $i$ choose a meeting germ $\mathsf G_i$ at $w_{\zeta_i}$ as in
Lemma~\ref{lem:wo-germ} whose parameter balls are so small that its defining solutions at the
centre avoid $\overline{\mathcal N_0}$; this is possible because, as the balls shrink to the
base parameters, these solutions converge uniformly to the arcs of\/ $w_{\zeta_i}$, which lie in
$\Gamma$ \textup{(}continuity of the flow and compactness\textup{)}. Choose a closed disc
$\Delta_i\subset D_{\mathsf G_i}$ about $\zeta_i$ not containing $z_*$, so small that the local
inverse of\/ $S^{\mathsf G_i}_{\hat F,E}$ is defined on a fixed neighbourhood $V_i$ of\/
$S(\Delta_i)$ for $(\hat F,E)$ near the centre \textup{(}Lemma~\ref{lem:wo-germ}(c)\textup{)}.
By
the locality part of\/ \ref{wo-W3}, $S^{\mathsf G_i}$ and its local inverse are those of the
centre along every probe whose support lies in $\mathcal N_0$.

(iii) The positions of the $S$-letters of the $k$-th copy of\/ $\mathsf D$ in $\mathsf D^\infty$
at $x'_0$ converge, as $k\to\infty$, to the corresponding positions of\/ $(\mathsf D,x_0)$, by
the continuity of the partial words of\/ $\mathsf D$ on their open admissible sets and
$\mathsf D^k(x'_0)\to x_0$. So there is $K_0$ such that, for $k\ge K_0$, the entry of the
$t$-th $S$-letter of the $k$-th copy lies in $\Int\Delta_{i(t)}$, where $\zeta_{i(t)}$ is the
entry of the $t$-th $S$-letter of\/ $(\mathsf D,x_0)$, and its input in $V_{i(t)}$ if the sign
is $-$. Since $z_*\notin\bigcup_i\Delta_i$, the use of\/ $z_*$ lies in a copy with number
$k_*<K_0$.

(iv) The entries of the copies with number $k<K_0$ other than $z_*$ and the entries of\/
$(\mathsf U,x'_0)$ are finitely many, and their meetings differ from $w_*$, because $z_*$ has a
single use and is not an entry of\/ $(\mathsf U,x'_0)$. Choose meeting germs $\mathsf g_i$ at
these meetings, and a germ $\mathsf G_*$ at $w_*$.

(v) Take the two value probes of Lemma~\ref{lem:wo-letter} at $\mathsf G_*$, with the
neighbourhood $\mathcal N_0$ and the germs $\mathsf g_i$ of (iv), for which $\dvar
S^{\mathsf G_*}(z_*)$ runs through two independent vectors; this shrinks the germs of (iv) and
$\mathsf G_*$, but not the limit germs. Along these probes the frozen step, the germs of (iv)
and, by (ii), the limit germs on $\Delta_i$ and $V_i$ are those of the centre.

The germ assignments of the statement are valid: in the copies $k\ge K_0$ the entries lie in
$\Int\Delta_{i(t)}\subset D_{\mathsf G_{i(t)}}$. At the centre all germs are restrictions of\/
$S$ (Lemma~\ref{lem:wo-germ}(c)), so the frozen words are the words $\mathsf D$, $\mathsf U$,
$\mathsf D^N$ there.

\emph{The box and $N$.} Apply Lemma~\ref{lem:wo-frozen} to $(\mathsf D,x_0)$ with the limit
germs (case \ref{wo-Ra}; in case \ref{wo-Rb}, $\mathsf D=f^j$), and choose $r_0$ so small that
the frozen word near $x_0$ is defined on $B_{2r_0}$ for $(\hat F,E)$ near the centre, the $S$-
letters acting on points of\/ $\Int\Delta_i$, respectively of\/ $V_i$. The matrix
$D\mathsf D(x_0)$ has the determinant one, because the step and $S$ preserve $\omega$ at the
centre \textup{(}for the closed words of two rings, Lemma~\ref{lem:wd-closed-group}\textup{)};
so its eigenvalues are real, $|\lambda_s|<1<|\lambda_u|$: non-real eigenvalues, being
conjugate with the product one, would lie on the unit circle, which is excluded for the
hyperbolic fixed point $x_0$. Take $r_*\le r_0$ and $H$ from Lemma~\ref{lem:wo-stable}. Along the probes the frozen word near $x_0$ is that of the
centre
on $B_{2r_*}$, since its letters are; by Lemma~\ref{lem:wo-stable}(b),
$H(\hat F_\epsilon,E_0,\cdot)=H(\mathsf eF_0,E_0,\cdot)$. Since $\mathsf D^k(x'_0)\to x_0$,
there
is $N\ge K_0$ such that $\mathsf D^{N+k}(x'_0)$ lies in the interior of $B_{r_*}$ for all
$k\ge0$. At the centre
$\mathsf E_N=\mathsf D^N$ near $x'_0$, and the frozen word near $x_0$ is $\mathsf D$ on
$B_{2r_*}$; by Lemma~\ref{lem:wo-stable}(a), $H(\mathsf eF_0,E_0,\mathsf D^N(x_0'))=0$, which
proves (a). In case \ref{wo-Ra} the germ $\mathsf G_*$ is assigned only to the single use of\/
$z_*$ in $(\mathsf D^N,x'_0)$, and all other germs of the three assignments are unchanged along
the probes.

\emph{Domain, regularity, locality.} By Lemma~\ref{lem:wo-frozen} there are $\hat U\times J$
and discs $B\subset\Int B_{2r_*}$, $B'$ on which the three components are defined, with
$\mathsf E_{N,\hat F,E}(B')\subset\Int B_{2r_*}$, and regular \textup{(}$H$ by
Lemma~\ref{lem:wo-stable}, composed with a regular map\textup{)}. Locality is as in
Proposition~\ref{prop:wo-E}; $H$ depends on $\hat F$ only through $\mathsf D_{\hat F,E}$ on
$B_{2r_*}$.

\emph{Rank at the centre.} The derivative of the first four rows in $(x,x')$ is
$\diag(D\mathsf D(x_0)-I,D\mathsf U(x'_0)-I)$, invertible because $x_0$ is hyperbolic and $1$ is
not an eigenvalue of\/ $D\mathsf U(x'_0)$. Consider a probe at $\mathsf G_*$ as above. In case
\ref{wo-Ra}: the words $\mathsf D$ near $x_0$ and $\mathsf U$ are computed with germs which are
not varied, so the first four rows are not varied; $H$ is not varied; and $z_*$ has exactly one
use in
$(\mathsf D^N,x'_0)$, so by Lemma~\ref{lem:wo-word-var} the variation of the fifth row is
$dH(\mathsf D^N(x_0'))\,D\mathsf E^{>}\,E_{t}\,\dvar S^{\mathsf G_*}(z_*)$, where $\mathsf
E^{>}$
is the part of\/ $\mathsf D^N$ after the use; $dH\ne0$ and $D\mathsf E^{>}E_t$ is invertible, so
one of the two probes varies the fifth row. In case \ref{wo-Rb}: the frozen step, hence
$\mathsf D=f^j$, $\mathsf E_N=f^{jN}$ and $H$, are not varied, so the first two rows and the
fifth row are not varied, and by Lemma~\ref{lem:wo-word-var} the variation of\/
$\mathsf U(x_0')-x_0'$ is $\Lambda(z_*)\dvar S^{\mathsf G_*}(z_*)$; as $\Lambda(z_*)$ is
invertible,
the two probes give two independent variations of these two rows, without changing the others.

In case \ref{wo-Ra} the matrix of the linear map of (R2) has, in the columns of\/ $(x,x')$, an
invertible $4\times4$ block in the first four rows, and a probe column which is zero in the
first four rows and nonzero in the fifth; so it has rank $5$. In case \ref{wo-Rb}, the columns
of\/ $x$ give the first two rows; the two probe columns give the vectors $(0,v,0)$ with $v$
running through a basis of\/ $\R^2$ in the rows $3,4$; and the columns of\/ $x'$ give
$(0,(D\mathsf U(x'_0)-I)\xi',dH\,D\mathsf E_N(x_0')\xi')$, where $dH\,D\mathsf E_N(x_0')\ne0$
because $D\mathsf E_N=Df^{jN}$ is invertible. Subtracting probe columns we obtain a column
$(0,0,c)$ with $c\ne0$. So in both cases (R2) holds at the centre, and by
Lemma~\ref{lem:rc-shrink} on a
neighbourhood.

\emph{Detection.} Under the hypotheses of (b) the first four components vanish, and the point
$y=\mathsf E_{N,\hat F,E}(x')\in B_{r_*}$ has all its iterates under the frozen word near
$x_0$ in $B_{r_*}$; by Lemma~\ref{lem:wo-stable}(a), $H(\hat F,E,y)=0$.
\end{proof}

\begin{remark}[the infinite tail]\label{rem:wo-tail}
The repetitions after the $N$-th one do not enter the chart. Their role is the following. At the
centre they stay in $B_{r_*}$, and the frozen word near $x_0$, computed with the limit germs,
computes them, because their entries lie in the discs $\Delta_i$ on which the limit germs are
restrictions of\/ $S$; this gives (a). Only finitely many germs are involved: the limit germs,
whose defining solutions avoid $\overline{\mathcal N_0}$ and which are therefore unchanged on
the
whole discs $\Delta_i$ along every probe supported in $\mathcal N_0$, and the finitely many
germs of step (iv), which are unchanged after shrinking. This is the isolation of the probe from
the tail; it is why $\mathcal N_0$ and the limit germs are chosen before the probe and the box
after it. The continuation of the hyperbolic fixed point is not needed: $H$ does not involve
the unknown
$x$, and the fixed point of\/ $\mathsf D_{\hat F,E}$ in $B_{r_*}$ lies on $\{H=0\}$ by (a).
That the detection property applies to the nearby violations, i.e. that the frozen words of
nearby configurations are the words of the chart and their tails stay in the box, is a
statement about records and belongs to the covering argument, not to this section.
\end{remark}

\subsection{Reduction}\label{ss:wo-reduction}

\begin{lemma}[conjugation by a letter]\label{lem:wo-conj}
Let\/ $(\mathsf D,\mathsf U,x,x')$ satisfy the hypotheses of \ref{K2} \textup{(}nontrivial
words,
$\mathsf D(x)=x$ hyperbolic, $\mathsf U(x')=x'$, $\mathsf D^k$ admissible at $x'$,
$\mathsf D^k(x')\to x$, $x\ne x'$\textup{)}, with $\mathsf D=g_k\cdots g_1$ reduced. Let\/
$\mathsf D'$ and $\mathsf U'$ be the reduced forms of\/ $g_1\mathsf Dg_1^{-1}$ and
$g_1\mathsf Ug_1^{-1}$, and $y=g_1(x)$, $y'=g_1(x')$. Then $(\mathsf D',\mathsf U',y,y')$
satisfy the same hypotheses, $D\mathsf D'(y)$ and $D\mathsf U'(y')$ are conjugate to
$D\mathsf D(x)$ and $D\mathsf U(x')$, and the positions and entries of\/
$(\mathsf D',y)$, $(\mathsf U',y')$ and $(\mathsf D'^k,y')$ are positions and entries of\/
$(\mathsf D,x)$, $(\mathsf U,x')$, $(\mathsf D^{k+1},x')$ or their images under $g_1$. For a
nontrivial word $\mathsf w$ admissible at $x$ with $\mathsf w(x)=x$ the same holds for the
reduced
form of\/ $g_1\mathsf wg_1^{-1}$ at $g_1(x)$, without the hypotheses on $x'$.
\end{lemma}

\begin{proof}
The letter $g_1$ is admissible at $x$ and at $\mathsf D^k(x')$ for every $k\ge0$ \textup{(}first
letter of\/ $\mathsf D$, admissible at $x$ and at $\mathsf D^k(x')$ because $\mathsf D^{k+1}$ is
admissible at $x'$\textup{)}, so $g_1^{-1}$ is admissible at $y$ and $y'$, with
$g_1^{-1}(y)=x$, $g_1^{-1}(y')=x'$. Hence $g_1\mathsf D^kg_1^{-1}$ is admissible at $y'$ and
$g_1\mathsf Dg_1^{-1}$, $g_1\mathsf Ug_1^{-1}$ at $y$, $y'$, with values
$g_1(\mathsf D^k(x'))$, $y$, $y'$. A reduction step does not decrease the admissible set and
does not change the value (cancelling $g g^{-1}$ removes two positions; merging $f^if^{i'}$ only
removes intermediate positions); so the reduced forms are admissible at the same points, with
the same values and, on the open admissible sets, the same derivatives
\textup{(}Lemma~\ref{lem:wd-adm}\textup{)}. The word $(g_1\mathsf Dg_1^{-1})^k$ is admissible at
$y'$: its $(j+1)$-th factor, $0\le j<k$, is applied at the point $g_1(\mathsf D^j(x'))$, at
which $g_1^{-1}$ is admissible with the value $\mathsf D^j(x')$
\textup{(}Lemma~\ref{lem:wd-adm}(c)\textup{)}, then $\mathsf D$ is admissible at
$\mathsf D^j(x')$ and $g_1$ at $\mathsf D^{j+1}(x')$; its value is $g_1(\mathsf D^k(x'))$. The
word $\mathsf D'^k$ is obtained from it by the reduction steps which reduce each factor to
$\mathsf D'$; so $\mathsf D'^k$ is admissible at $y'$ with
$\mathsf D'^k(y')=g_1(\mathsf D^k(x'))\to g_1(x)=y$, by the continuity of\/ $g_1$ on its open
admissible set. By the injectivity of\/ $g_1$, $y\ne y'$. By the chain rule
$D\mathsf D'(y)=Dg_1(x)D\mathsf D(x)Dg_1(x)^{-1}$, and similarly for $\mathsf U'$; so $y$ is a
hyperbolic fixed point of\/ $\mathsf D'$. The words $\mathsf D'$, $\mathsf U'$ are nontrivial
by Lemma~\ref{lem:wd-group} \textup{(}a conjugate of a nontrivial element is
nontrivial\textup{)}. The statement on positions is clear from the construction.
\end{proof}

\begin{lemma}[reduction]\label{lem:wo-reduction}
Let\/ $(F,E)$ be physical, let\/ $\Reg_{F,E}$ satisfy \ref{Pe1} \textup{(}no configuration of
type P1\textup{)}, and let a passage at $(F,E)$ as in Section~\ref{ss:wo-setting} have, for
every regular chart\/ $\mathcal U$ contained in a member of the cover, no configuration of
type E, C or R for the branch $S_{\mathcal U}$. Then \ref{K1} and \ref{K2} hold locally with
respect to the cover, in the sense of Section~\ref{ss:wd-meetings}. For an arrow: if for
every small open set\/ $\mathcal D'\subset\mathcal D$ there is no configuration of type E, C
or R for the restriction of $S$ to\/ $\mathcal D'$, then the arrow satisfies \ref{K1},
\ref{K2} in the local sense of Section~\ref{ss:models-arrow}.
\end{lemma}

\begin{proof}
Fix $\mathcal U$ and $S=S_{\mathcal U}$. Words admissible at a point of\/ $\Int\fA$ have all
their positions in $\Int\fA$ and all their entries in $\pi_-(\mathcal U)$. Since \ref{Pe1}
holds, every periodic point $y$ of\/ $f$ in $\Int\fA$ satisfies the conclusion of
Lemma~\ref{lem:wo-classes}(b); hence a finite set of entries with an excess is a configuration
of type E, and by hypothesis no set of entries has an excess.

\emph{\ref{K1}.} Let\/ $\mathsf w$ be nontrivial, admissible at $x$, $\mathsf w(x)=x$, and
suppose that $D\mathsf w(x)$ has an eigenvalue $\mu$ which is a root of unity. Replace $\mathsf
w$
by its reduced form; it is nonempty, admissible at $x$, with the same value and derivative (see
the proof of Lemma~\ref{lem:wo-conj}). By Lemma~\ref{lem:wo-walks}: in case (a),
$\mathsf w=f^j$ and $x$ is periodic with minimal period $q\mid j$, and $\mu$ is an eigenvalue
of\/
$Df^j(x)$, contrary to Lemma~\ref{lem:wo-classes}(b). In case (b1), $D\mathsf w(x)$ is conjugate
to $Df^j(y)$ with $y$ periodic and $j$ a nonzero multiple of its period; again contrary to
Lemma~\ref{lem:wo-classes}(b). In case (b2), $D\mathsf w(x)$ is conjugate to $M^k$, $M=D\mathsf
c(y)$, and $\mu=\lambda^k$ for an eigenvalue $\lambda$ of\/ $M$ \textup{(}the eigenvalues of\/
$M^k$ are the $k$-th powers of those of\/ $M$\textup{)}, so $\lambda$ is a root of unity; the
edges of the cycle $C$ with the point $y$ form a configuration of type C (its vertices are free
by Lemma~\ref{lem:wo-structure}(b), and $\mathsf c$ is its circuit word at $y$). Each case
contradicts the hypotheses. Words with an empty reduced form are not nontrivial and are not
concerned.

\emph{\ref{K2}.} Let\/ $(\mathsf w,\mathsf u,x,x')$ violate \ref{K2}. Replace $\mathsf w$,
$\mathsf u$ by their reduced forms; as in the proof of Lemma~\ref{lem:wo-conj} all the
hypotheses
are preserved \textup{(}the reduced form of\/ $\mathsf w^k$ is that of\/ $(\mathsf w_{\mathrm
{red}})^k$\textup{)}. Apply Lemma~\ref{lem:wo-conj} repeatedly with the first letter, as long as
$\mathsf D$ (the current $\mathsf w$) is not cyclically reduced; each step shortens the reduced
form of\/ $\mathsf D$ (the first letter cancels against the last one or merges with it), so the
process stops, with a cyclically reduced nonempty $\mathsf D$ \textup{(}nonempty by
nontriviality\textup{)}. We obtain $(\mathsf D,\mathsf U,x,x')$ satisfying the hypotheses of
\ref{K2}, with $\mathsf D$ cyclically reduced. By the \ref{K1} part, no eigenvalue of\/
$D\mathsf U(x')$ is a root of unity; in particular $1$ is not an eigenvalue.

\emph{Case (i): $\mathsf D$ contains an $S$-letter.} If its first letter is a power $f^b$,
apply Lemma~\ref{lem:wo-conj} once more: $\mathsf D=\mathsf Wf^b$ becomes $f^b\mathsf W$, which
is cyclically reduced and begins with an $S$-letter \textup{(}the last letter of\/ $\mathsf D$
is an $S$-letter, since the first one is a power of\/ $f$\textup{)}. By
Lemma~\ref{lem:wo-infinite} with $Z_0=Z(\mathsf D,x)\cup Z(\mathsf U,x')$, there is an entry
$z_*\notin Z_0$ with exactly one use in $\mathsf D^\infty$ at $x'$. So
$(\mathsf D,\mathsf U,x,x')$ is a configuration of type R, case \ref{wo-Ra}.

\emph{Case (ii): $\mathsf D=f^j$.} Then $x$ is a periodic point of\/ $f$. The point $x'$ is not
periodic: otherwise $\mathsf D^k(x')=f^{jk}(x')$ would take finitely many values, would be
eventually equal to $x$, and $x'=f^{-jk}(x)$ would be periodic with
$f^{jk'}(x')=f^{-jk}(x)=x'$ for all $k'$ \textup{(}$f^j$ fixes every point of the orbit of\/
$x$, whose period divides $j$\textup{)}, contradicting $f^{jk'}(x')\to x\ne x'$. Hence
$\mathsf U$ is not a power of\/ $f$ and contains an $S$-letter. By Lemma~\ref{lem:wo-walks}(b),
$\mathsf U=\mathsf P^{-1}\mathsf Z\mathsf P$ as words, with $y=\mathsf P(x')$, $\mathsf Z(y)=y$
and $K=D\mathsf Z(y)$ equal to $Df^{j'}(y)$ \textup{(}case (b1), $y$ periodic, $j'$ a nonzero
multiple of its period\textup{)} or to $M^k$, $M=D\mathsf c(y)$ \textup{(}case (b2)\textup{)}.
By Lemma~\ref{lem:wo-classes}(b), respectively because there is no configuration of type C and
hence no eigenvalue of\/ $M$ is a root of unity, $K-I$ is invertible, and in case (b2)
$\sum_{s=0}^{k-1}M^s$ is invertible \textup{(}its eigenvalues are $k$ or
$(\lambda^k-1)/(\lambda-1)$ for the eigenvalues $\lambda\ne1$ of\/ $M$\textup{)}.

If\/ $\mathsf P$ contains an $S$-letter, let $z_*$ be the entry of its last $S$-letter. The
walk of
$\mathsf P$ is a path, so $z_*$ has exactly one use in $(\mathsf P,x')$; it is not an entry of\/
$(\mathsf Z,y)$ \textup{(}in case (b1) $\mathsf Z$ has no $S$-letter; in case (b2) the edges of
$\mathsf Z$ are those of\/ $C$, and the path uses no edge of\/ $C$\textup{)}; and its uses in
$(\mathsf U,x')$ are the one in $\mathsf P$ and the reversed one in $\mathsf P^{-1}$. Write
$\mathsf P=f^{b}T\mathsf P_1$ with $T$ this $S$-letter. For a family $S_\tau$ as after
Definition~\ref{def:wo-R}, $\mathsf U_\tau=\mathsf P_\tau^{-1}\circ\mathsf Z\circ\mathsf P_\tau$
near $x'$, so
\[
 \Lambda(z_*)s=\partial_\tau\mathsf U_\tau(x')=D\mathsf P(x')^{-1}(K-I)\,\partial_\tau
 \mathsf P_\tau(x'),\qquad\partial_\tau\mathsf P_\tau(x')=Df^b(o)\,E\,s ,
\]
where $o$ is the output of\/ $T$ and $E\in\{I,-DS(z_*)^{-1}\}$; so $\Lambda(z_*)$ is invertible.
If\/ $\mathsf P=f^b$ has no $S$-letter, then case (b2) holds \textup{(}in case (b1) the vertex
$[x']$ would be periodic\textup{)}, $\mathsf U=f^{-b}\mathsf c^kf^b$, and we let $z_*$ be the
entry of an edge of\/ $C$; it has one use in $\mathsf c$ and $k$ uses in $\mathsf U$. Writing
$\mathsf c=\mathsf AT\mathsf B$ with $T$ this use, $\partial_\tau\mathsf c_\tau(y)=D\mathsf A\,E
\,s$ and, since $\mathsf c(y)=y$, $\partial_\tau\mathsf c_\tau^k(y)=\sum_{s'=0}^{k-1}
M^{k-1-s'}\partial_\tau\mathsf c_\tau(y)$; so $\Lambda(z_*)=Df^{-b}(y)\bigl(\sum_{s'=0}^{k-1}
M^{s'}\bigr)D\mathsf A\,E$ is invertible. In both subcases $(f^j,\mathsf U,x,x')$ is a
configuration of type R, case \ref{wo-Rb}. Hence \ref{K2} holds.

\emph{Arrows.} Let\/ $\mathcal D'\subset\mathcal D$ be a small open set. The same proof
applies to the closed words of the two rings formed with $f_1$, $f_2$, with the domains
$\mathcal D_{f_i}=\Int\fA_i$, and the restriction of $S$ to\/ $\mathcal D'$, with the changes
of Remark~\ref{rem:wo-arrows};
Lemma~\ref{lem:wo-conj} keeps both points on one ring, and periodic points of\/ $f_i$ in
$\Int\fA_i$ are treated by Lemma~\ref{lem:wo-classes}(b) for the twist chart of ring $i$. Thus
\ref{K1}, \ref{K2} hold for these words. By Lemma~\ref{lem:vi-separation}\,(b) every point
of\/ $\mathcal D$ has a small neighbourhood, so the arrow satisfies \ref{K1}, \ref{K2} in the
local sense.
\end{proof}

\begin{remark}[two rings]\label{rem:wo-arrows}
For an arrow (on a small open set\/ $\mathcal D'$) the meeting germs are the arrow germs of
Definition~\ref{def:sl-arrow-germ} with base points $w\in\mathcal U=\pi_-^{-1}(\mathcal D')$,
and \ref{wo-W1}--\ref{wo-W3} are taken from Lemma~\ref{lem:sl-arrow}: the labels are read at
the fixed indices $n_-<0$ in the first chart and $n_+>0$ in the second one, the frozen branch
$S_{\mathsf G}=P^+\circ(P^-)^{-1}$ is defined on a neighbourhood of\/ $\pi_-(w)$, regular with
four space derivatives, and equals $S$ at the centre; so Lemma~\ref{lem:wo-germ} holds with
$S^{\mathsf G}=S_{\mathsf G}$, without the conversion to the index $0$ \textup{(}formally
$n^\pm=0$ and no frozen step in (c)\textup{)}, its part (a) being given by the construction
of the arrow \textup{(}the two sides are transverse at the points of\/ $\fM$,
Section~\ref{ss:models-arrow}\textup{)} and by Lemma~\ref{lem:sl-arrow} \textup{(}completeness
and $j_0\ne0$ at the centre\textup{)}. In
Lemma~\ref{lem:wo-letter}, Corollary~\ref{cor:sl-branch} holds with $\sigma_{2*}$ in place
of\/ $\sigma_*$ \textup{(}Lemma~\ref{lem:sl-arrow}\textup{)}, $X^\omega_h$ is the field of\/
$\omega_2=dp_2\wedge da_2$, and (c) reads $\dvar S^{\mathsf
G}(z_e)=\sigma_{2*}X^{\omega_2}_h(y_e)$,
$\mathfrak l=\sigma_{2*}DX^{\omega_2}_h(y_e)$. The hypothesis of\/ \ref{wo-W3} for two different
base points in $\mathcal U$ holds because $\mathcal D'$ is small
\textup{(}\ref{wo-W4}\textup{)}.
At the centre $S^*\omega_2=\sigma_1\sigma_2\,\omega_1$ (Lemma~\ref{lem:sl-arrow}); this is used
only through $\det M=1$ for closed words at the centre. The graph has the vertices of the two
rings; its edges join a vertex of ring
$1$ to a vertex of ring $2$, so there are no loops and simple cycles have even length; the
results of Sections~\ref{ss:wo-graph} and~\ref{ss:wo-walks} are purely combinatorial or use the
uniqueness of exponents in a free class, which holds on each ring, and they apply verbatim to
composable words. In Proposition~\ref{prop:wo-C} the circuit word is closed, and
$\det M=1$ at the centre by Lemma~\ref{lem:wd-closed-group}. In Lemma~\ref{lem:wo-classes}(b)
the twist charts
are those of Proposition~\ref{prop:ring-family} of the two families. The charts are route charts
for the route of the arrow.
\end{remark}
}{}
\IfFileExists{sections/54-covering.tex}{\section{Records and the covering}\label{sec:covering}

In this section Theorem~\ref{thm:vi-main} is proved. Sections~\ref{sec:periodic},
\ref{sec:sides} and~\ref{sec:words-charts} provide, for every configuration of one of the
types of Section~\ref{ss:vi-plan} at a pair $(F_0,E_0)$, a route chart which vanishes at all
the configurations of the same type of a \emph{frozen structure} which is attached to the
given pair. A violation at a nearby pair $(F,E)$ is, however, a configuration of the objects
which Parts~VI and~VII construct for $(F,E)$ itself, and these objects do not depend
continuously on the pair. We show that such a configuration is also a configuration of the
frozen structure, provided that it is close to the given one in a suitable sense. The
closeness is expressed by means of \emph{records}: a record consists of the pair, of the
points of the level which form the configuration, of the invariant sets and the orbits which
certify it, and of finitely many discrete \emph{marks}. The records of one route form a
space with a countable base, and Proposition~\ref{prop:rc-cover} applies.

\subsection{Spaces of records}\label{ss:cv-spaces}

\begin{lemma}\label{lem:cv-separable}
Let $M$ be a separable metric space.
\begin{enumerate}[label=\textup{(\alph*)},leftmargin=*]
\item The set\/ $\mathfrak K(M)$ of the nonempty compact subsets of $M$, with the distance of
Hausdorff, is a separable metric space.
\item The set\/ $\mathfrak c(M)$ of the convergent sequences $(x_k)_{k\ge0}$ of points of
$M$, with the distance $\sup_k\dist(x_k,x_k')$, is a separable metric space.
\item A subspace of a separable metric space, a finite product of separable metric spaces
and a disjoint union of countably many separable metric spaces have countable bases.
\end{enumerate}
\end{lemma}

\begin{proof}
Let $M_0$ be a countable dense subset of $M$. (a) The finite subsets of $M_0$ form a
countable set, which is dense: a compact set is covered by finitely many balls of radius
$\epsilon$ with centres in $M_0$ which meet it, and its distance from the set of these
centres is at most $\epsilon$. (b) The sequences with values in $M_0$ which are constant from
some index on form a countable set. If $x_k\to x$, we take $q\in M_0$ with
$\dist(q,x)<\epsilon$, an index $k_0$ with $\dist(x_k,x)<\epsilon$ for $k\ge k_0$, and
$q_k\in M_0$ with $\dist(q_k,x_k)<\epsilon$ for $k<k_0$; the sequence
$q_0,\dots,q_{k_0-1},q,q,\dots$ is at a distance less than $2\epsilon$ from the given one.
(c) A separable metric space has a countable base, and the three operations preserve this
property.
\end{proof}

All the records below are finite collections of the following components: the pair
$(F,E)\in X\times\R$; real numbers; points of the phase space\/ $\T^n\times\R^n$; lines in
its tangent spaces, that is, points of the projectivized tangent bundle; nonempty compact
subsets of the phase space, with the distance of Hausdorff; convergent sequences of points
or of real numbers, with the uniform distance; and \emph{marks}, which are elements of
countable sets \textup{(}integers, rational numbers, integer matrices, words\textup{)}. The
marks of a record determine the list of its other components. The set of the records with
given marks is a subset of a product of separable metric spaces, and the set of all the
records of a route is the disjoint union of these sets over the marks; by
Lemma~\ref{lem:cv-separable} it has a countable base. Two records are \emph{$\delta$-close}
if they have the same marks and the distances between their corresponding components are
less than $\delta$; the records which are $\delta$-close to a record $v$ form a
neighbourhood of $v$. The map $\pr$ sends a record to its pair $(F,E)$. Throughout the
section a route $\mathfrak r^\varrho$ is fixed, and for $(F,E)\in\mathbf P$ we write
$\Reg=\Reg^\varrho_{F,E}$, $\phi^t$ for the flow of $H+F$, and $X_F$ for its vector field
\textup{(}$X$ denotes the space of the perturbations\textup{)}.

\subsection{Records of the periodic violations}\label{ss:cv-periodic}
For a cycle $\gamma$ in $\Reg$ and a complex number $\zeta$ let $a(\gamma,\zeta)$ be the
dimension of the kernel of $M-\zeta$, where $M$ is the derivative of the return map of a
local section at a point of $\gamma$. The return maps of two local sections are conjugate,
so this number does not depend on the section, and $a(\gamma,\zeta)\ge1$ if and only if
$\zeta$ is a multiplier of $\gamma$.

\begin{definition}[periodic records]\label{def:cv-periodic}
Let $(F,E)\in\mathbf P$.
\begin{enumerate}[label=\textup{(\roman*)},leftmargin=*]
\item A \emph{record of type P1} is a tuple $(F,E,\gamma,\tau;\zeta,a)$, where $\gamma$ is a
cycle in $\Reg$ with the minimal period $\tau$, $\zeta$ is a root of unity which is a
multiplier of $\gamma$, and $a=a(\gamma,\zeta)$. The marks are $\zeta$ and $a$.
\item A \emph{record of type P2} is a tuple $(F,E,\gamma,\tau,\gamma',\tau';k,k')$, where
$\gamma\ne\gamma'$ are cycles in $\Reg$ with the minimal periods $\tau,\tau'$, neither of
which has the multiplier $1$, and $k,k'$ are positive integers with
$k\mathcal A(\gamma)=k'\mathcal A(\gamma')$. The marks are $k$ and $k'$.
\item A \emph{record of type P3} is a tuple
\[
 \bigl(F,E,\gamma_1,\tau_1,\gamma_2,\tau_2,(x^-_l),(\sigma^-_l),(x^+_l),(\sigma^+_l),S,
 \ell;\,M_1,t_1,M_2,t_2\bigr)
\]
with the following properties. The sets $\gamma_1,\gamma_2$ are hyperbolic cycles in $\Reg$,
equal or not, with the minimal periods $\tau_1,\tau_2$. The sequences $(x^\mp_l)_{l\ge0}$
consist of points of\/ $\Reg$ and converge to points $w_1\in\gamma_1$, $w_2\in\gamma_2$; the
matrix $M_i$ is a clock chart of Lemma~\ref{lem:pv-chart} at $w_i$, and its clock takes the
rational value $t_i$ at $w_i$ and at all the points of the sequence $(x^-_l)$ for $i=1$,
respectively $(x^+_l)$ for $i=2$. For all $l\ge0$
\[
 x^-_l=\phi^{\sigma^-_l}(x^-_{l+1}),\qquad x^+_{l+1}=\phi^{\sigma^+_l}(x^+_l),\qquad
 |\sigma^-_l-\tau_1|\le\tfrac14\tau_1,\qquad|\sigma^+_l-\tau_2|\le\tfrac14\tau_2 ,
\]
and $x^+_0=\phi^S(x^-_0)$ with $S>0$; the arcs of the orbit between these points lie in
$\Reg$. The point $x^-_0$ does not lie on a cycle. Finally $\ell$ is a line in the tangent
space of the level at $x^+_0$, different from the line of the vector field, which is
contained in $E^u_{x^+_0}\cap E^s_{x^+_0}$
\textup{(}Lemma~\ref{lem:ch-local}\textup{)}. The marks are $M_1,t_1,M_2,t_2$.
\end{enumerate}
\end{definition}

In (iii) \textup{(}Figure~\ref{fig:p3}\textup{)} the arcs of the backward orbit of $x^-_0$ between consecutive points of the first
sequence converge to $\gamma_1$, because their lengths are bounded and their initial points
converge to $w_1$; hence $x^-_0\in W^u_\Reg(\gamma_1)$, in the same way
$x^+_0\in W^s_\Reg(\gamma_2)$, and the point $x^+_0$ of
$W^u_\Reg(\gamma_1)\cap W^s_\Reg(\gamma_2)$ is not a link, by
Lemma~\ref{lem:ch-local}\,(c). The sequences $(\sigma^\mp_l)$ converge: for large $l$ the
number $\sigma^-_l$ is the time of the return of a point which tends to $w_1$ to a local
section through $w_1$, in a window around $\tau_1$.

The next lemma extends Lemma~\ref{lem:pv-tail}\,(d) to the points of the local invariant
manifolds of Lemma~\ref{lem:pv-disc} which are not close to the fixed point, and to the
parameters near the centre.

\begin{lemma}\label{lem:cv-tangent}
Let $\gamma$ be a hyperbolic cycle of\/ $\Reg_{\hat F_0,E_0}$ with data
$(\Sigma,y_0,T_1,T_2)$ as in Lemma~\textup{\ref{lem:pv-cycle}}, let $R$ be its window map
and\/ $\mathsf B_r\subset V$ a box of Lemma~\textup{\ref{lem:pv-disc}}. There is a
neighbourhood\/ $\hat U\times J$ of\/ $(\hat F_0,E_0)$ such that the following holds for
every $F$ in the sector with\/ $(\mathsf eF,E)\in\hat U\times J$, where we omit the index
$(\mathsf eF,E)$. Let $y_*$ be the fixed point of $R$ in\/ $\mathsf B_{3r}$, $\gamma'$ the
cycle of\/ $\Reg_{F,E}$ through $\iota(y_*)$, and let $q\in\mathsf B_r$ be a point which has
a sequence $(q_{-l})_{l\ge0}$ of backward iterates of $R$ in the interior of\/
$\mathsf B_r$, with $q_{-0}=q$. Then $\gamma'$ is hyperbolic, $\iota(q)\in W^u_\Reg(\gamma')$,
and
\[
 E^u_{\iota(q)}=\R\,X_F(\iota(q))\oplus D\iota(q)\,T_q\mathsf W^u .
\]
The same holds for the points whose forward iterates lie in the interior of\/
$\mathsf B_r$, with $W^s_\Reg(\gamma')$, $E^s$ and\/ $\mathsf W^s$.
\end{lemma}

\begin{proof}
By Lemma~\ref{lem:pv-cycle}\,(c) the orbit of $\iota(y_*)$ is a cycle whose multipliers are
the eigenvalues of $DR(y_*)$; by the continuity of $DR$ and of $y_*$
\textup{(}Lemma~\ref{lem:pv-disc}\,(a)\textup{)} they do not lie on the unit circle if the
neighbourhood is small. By Lemma~\ref{lem:pv-disc}\,(b), $q\in\mathsf W^u$ and
$q_{-l}\to y_*$. The backward orbit of $\iota(q)$ is the union of the arcs of $R$ from the
points $\iota(q_{-l-1})$, which lie in $\Reg$ by Lemma~\ref{lem:pv-window}\,(a); the map
$(\sigma,y)\mapsto\phi^\sigma(\iota(y))$ is uniformly continuous on $[0,T_2]\times\mathsf B_r$
and the arc of $y_*$ is $\gamma'$, so these arcs converge to $\gamma'$. Thus
$\iota(q)\in W^u_\Reg(\gamma')$.

Let\/ $\mathcal U'$ be the neighbourhood of $\gamma'$ of Lemma~\ref{lem:ch-data}. For $l$
large and $y\in\mathsf W^u$ close to $q_{-l}$, the backward sequence of $y$ stays within
$\frac43|y-y_*|$ of $y_*$ by Lemma~\ref{lem:pv-disc}\,(b), applied to $y$ and to the fixed
point; so the whole backward orbit of $\iota(y)$ lies in\/ $\mathcal U'$. Let $x_l=\iota(q_{-l})$
and let $W^u_{x_l}$ be the submanifold of Lemma~\ref{lem:ch-local}\,(b). By (iii) of that
lemma $\iota(y)\in W^u_{x_l}$ for these $y$; hence
$D\iota(q_{-l})T_{q_{-l}}\mathsf W^u\subset T_{x_l}W^u_{x_l}=E^u_{x_l}$. The field $X_F$ is
tangent to $W^u_{x_l}$ and transversal to the section, and the dimensions of\/
$\mathsf W^u$ and of $E^u_{x_l}$ are $n-1$ and $n$. Therefore
$E^u_{x_l}=\R X_F(x_l)\oplus D\iota(q_{-l})T_{q_{-l}}\mathsf W^u$.

The points $q_{-j}$, $j\le l$, lie in the interior of the box; so $R^l$ maps the points of\/
$\mathsf W^u$ near $q_{-l}$ to points of\/ $\mathsf B_r$ which have backward sequences in
the box, that is, into\/ $\mathsf W^u$. Since $R^l$ is a local diffeomorphism,
$DR^l(q_{-l})T_{q_{-l}}\mathsf W^u=T_q\mathsf W^u$. Differentiating
$\iota(R^l(y))=\phi^{T^{(l)}(y)}(\iota(y))$, where $T^{(l)}$ is the sum of the times of the
$l$ returns, we get
$D\iota(q)DR^l(q_{-l})\nu=D\phi^{t}(x_l)D\iota(q_{-l})\nu+(dT^{(l)}\nu)\,X_F(\iota(q))$ with
$t=T^{(l)}(q_{-l})$. Hence
$D\phi^t(x_l)E^u_{x_l}=\R X_F(\iota(q))\oplus D\iota(q)T_q\mathsf W^u$, and the left-hand side
is $E^u_{\iota(q)}$ by the remark at the beginning of Section~\ref{ss:pv-P3}.
\end{proof}

\begin{proposition}[periodic records]\label{prop:cv-periodic}
\begin{enumerate}[label=\textup{(\alph*)},leftmargin=*]
\item Let $(F,E)\in\mathbf P$. If\/ $\Reg$ does not satisfy the periodic exclusions
\ref{Pe1}--\ref{Pe3}, there is a record of type P1, P2 or P3 with the pair $(F,E)$.
\item For every record $v$ of type P1, P2 or P3 there are $\delta>0$ and a route chart
$\hat Q_v$ for $\mathfrak r^\varrho$ such that $\pr(v')\in\cZ(\hat Q_v)$ for every record
$v'$ of the same type which is $\delta$-close to $v$.
\end{enumerate}
\end{proposition}

\begin{proof}
(a) If \ref{Pe1} fails, a cycle with a multiplier which is a root of unity gives a record
of type P1. Let \ref{Pe1} hold. If \ref{Pe2} fails for $\gamma\ne\gamma'$ and $k,k'$, we
have a record of type P2, since $1$ is not a multiplier. Let \ref{Pe3} fail: there are
hyperbolic cycles $\gamma_1,\gamma_2$ and a point
$x\in W^u_\Reg(\gamma_1)\cap W^s_\Reg(\gamma_2)$ which is not a link. By Case~1 of the proof
of Lemma~\ref{lem:pv-reduction}, $x$ does not lie on a cycle. For a point of $\gamma_i$ an
index of the clock chart of Lemma~\ref{lem:pv-chart} is an index $j$ for which\/
$|\partial_{p_j}H|$ is maximal; the sets of the points of $\gamma_i$ at which a given index
is maximal are closed and cover $\gamma_i$, so one of them contains an open arc. On this
arc one matrix $M_i$ is a clock chart of Lemma~\ref{lem:pv-chart} at every point, and its
clock is strictly monotone along the flow; let $w_i$ be a point of the arc at which the
clock has a rational value $t_i$. Let\/ $\Sigma_i$ be the clock section of
Lemma~\ref{lem:pv-section}\,(c) at $w_i$, with the data of Lemma~\ref{lem:pv-cycle} and a
box\/ $\mathsf B_{r_i}$ of Lemma~\ref{lem:pv-disc}. By Lemma~\ref{lem:pv-tail}\,(a), (b) and
Lemma~\ref{lem:pv-disc}\,(b), (c) there are points
$x^-_l=\phi^{-t^-_l}(x)=\iota_1(y^-_l)$ and $x^+_l=\phi^{t^+_l}(x)=\iota_2(y^+_l)$,
$1\le t^\mp_0<t^\mp_1<\dots$, which are consecutive returns to the sections and converge to
$w_1$, $w_2$. The times $\sigma^\mp_l$ between them are values of the continuous return
time at points which converge to the fixed point, so they converge to $\tau_i$; dropping
finitely many points we obtain the inequalities of
Definition~\ref{def:cv-periodic}\,(iii). The arcs lie in $\Reg$ by
Lemma~\ref{lem:pv-window}\,(a), the points lie on the hypersurfaces where the clocks have
the values $t_i$, and $S=t^-_0+t^+_0>0$. Since $x$ is not a link, $E^u_x\cap E^s_x$
contains a line other than that of the field \textup{(}Lemma~\ref{lem:ch-local}\,(c)\textup{)};
its image under $D\phi^{t^+_0}(x)$ is the line $\ell$, by the invariance of $E^u$ and
$E^s$.

(b) \emph{Type P1.} Let $v=(F,E,\gamma,\tau;\zeta,a)$. We take a point $w_0\in\gamma$, a
clock section\/ $\Sigma$ with $\gamma\cap\overline\Sigma=\{w_0\}$, $w_0=\iota(y_0)$
\textup{(}Lemma~\ref{lem:pv-section}\,(c)\textup{)}, and the numbers
$T_1=\min(\epsilon_0,\frac12\tau)$, $T_2=\frac32\tau$ of Lemma~\ref{lem:pv-cycle}. This is a
P1 datum at $(\mathsf eF,E)$; its multiplicity is $a$, because the window map is conjugate
to the return map of a local section \textup{(}proof of
Lemma~\ref{lem:pv-window}\,(e)\textup{)}. Let $\hat Q_v$ be the route chart of
Proposition~\ref{prop:pv-P1}, on\/ $\hat U\times B\times J$. Let
$v'=(F',E',\gamma',\tau';\zeta,a)$ be $\delta$-close to $v$. For small $\delta$ we have
$(\mathsf eF',E')\in\hat U\times J$, and $\gamma'$ has a point in a small neighbourhood of
$w_0$; the clock is monotone along its orbit, so this orbit meets the section of
$(\mathsf eF',E')$ at a point $\iota_{\mathsf eF',E'}(y')$ with $y'\in B$. Since
$\tau'\in(T_1,T_2)$ and the orbit returns to this point after the time $\tau'$, the
uniqueness in Lemma~\ref{lem:pv-window}\,(a) gives $R_{\mathsf eF',E'}(y')=y'$, with the time
$\tau'$. As above, the kernel of $DR_{\mathsf eF',E'}(y')-\zeta$ has the dimension
$a(\gamma',\zeta)=a$. By the detection property, $\hat Q_v(\mathsf eF',y',E')=0$.

\emph{Type P2.} The data of Lemma~\ref{lem:pv-cycle} for $\gamma$ and $\gamma'$, chosen as
for the type P1, form a P2 datum; let $\hat Q_v$ be the chart of
Proposition~\ref{prop:pv-P2}. For a $\delta$-close record the two cycles give fixed points
of the two window maps in the neighbourhoods $V$, $V^\sharp$, as for the type P1, and the
detection property applies.

\emph{Type P3.} Let $v$ be as in Definition~\ref{def:cv-periodic}\,(iii). Let\/ $\Sigma_i$ be
the clock section of Lemma~\ref{lem:pv-section}\,(c) at $w_i$, which has the matrix $M_i$
and the clock value $t_i$, with the data of Lemma~\ref{lem:pv-cycle} for $\gamma_i$,
$T_{i,1}=\min(\epsilon_{0,i},\frac12\tau_i)$, $T_{i,2}=\frac32\tau_i$, the window maps $R_i$
and boxes\/ $\mathsf B_i=\mathsf B_{r_i}$ of Lemma~\ref{lem:pv-disc}, so small that
$q_0=x^-_0$ does not lie in the tubes of $R_i$ over them; this is possible because $q_0$
does not lie on $\gamma_i$. A point of the level near $w_i$ at which the clock of $M_i$ has
the value $t_i$ lies on\/ $\Sigma_i$ \textup{(}Lemma~\ref{lem:pv-section}\,(a)\textup{)}. Hence
there is $l_1\ge1$ such that for $l\ge l_1$ the points $x^-_l$ lie on\/ $\Sigma_1$, with
coordinates $y^-_l$ in a neighbourhood of $y_{1,0}$ whose closure lies in the interior
of\/ $\mathsf B_1$ and in the set\/ $\mathsf V_{1*}$ of Lemma~\ref{lem:pv-tail}\,(d). The orbit
passes from $x^-_{l+1}$ to $x^-_l$ in the time $\sigma^-_l\in(T_{1,1},T_{1,2})$; by the
uniqueness in Lemma~\ref{lem:pv-window}\,(a), $R_1(y^-_{l+1})=y^-_l$. Thus
$q_1=y^-_{l_1}$ has a backward sequence in the box, and $q_1\in\mathsf W^u_1$. In the same
way $q_2=y^+_{l_2}\in\mathsf W^s_2$ for a large $l_2$. The orbit passes from $\iota_1(q_1)$
through $q_0$ to $\iota_2(q_2)$ in the time
$S_{\mathrm t}=\sum_{l<l_1}\sigma^-_l+S+\sum_{l<l_2}\sigma^+_l$, and as in the proof of
Lemma~\ref{lem:pv-reduction} there is a window $[S_1,S_2]$ around $S_{\mathrm t}$ with the
window map\/ $\Phi$ from\/ $\Sigma_1$ to\/ $\Sigma_2$, $\Phi(q_1)=q_2$. Let $\ell_2$ be the
image of $\ell$ under the derivative of the flow from $x^+_0$ to $x=\iota_2(q_2)$. It lies
in $E^u_x\cap E^s_x$, which by the proof of Lemma~\ref{lem:pv-trace} is
$\R X_F(x)\oplus D\iota_2\bigl(D\Phi(q_1)T_{q_1}\mathsf W^u_1\cap T_{q_2}\mathsf W^s_2\bigr)$;
since $\ell_2$ is not the line of the field, its projection along $X_F(x)$ is
$D\iota_2(\R v_0)$ with a vector $v_0\ne0$ of the intersection. We have obtained a P3 datum.
Let $\hat Q_v$ be the chart of Proposition~\ref{prop:pv-P3}, with the neighbourhoods\/
$\mathsf V$ of $q_1$ and\/ $\mathsf L$ of $[v_0]$.

Let $v'$ be $\delta$-close to $v$, with the points $x'^\mp_l$, the times $\sigma'^\mp_l$,
$S'$ and the line $\ell'$, at the pair $(F',E')$. The points $x'^-_l$, $l\ge l_1$, lie on the
level of $(F',E')$, the clock of $M_1$ has the value $t_1$ at them, and they are within
$\delta$ of the points $x^-_l$, whose coordinates form a compact subset of the interior of
the box. Hence, for small $\delta$, they lie on the section\/ $\Sigma_1$ of
$(\mathsf eF',E')$, with coordinates $y'^-_l$ in the interior of\/ $\mathsf B_1$, and
$y'^-_{l_1}\in\mathsf V$. The times $\sigma'^-_l$ lie in $(T_{1,1},T_{1,2})$, because
$\tau'_1$ is close to $\tau_1$; so $R_{1,\mathsf eF',E'}(y'^-_{l+1})=y'^-_l$ by the
uniqueness in Lemma~\ref{lem:pv-window}\,(a), and $q'_1=y'^-_{l_1}$ has a sequence of backward
iterates in the interior of the box. In the same way the forward iterates of
$q'_2=y'^+_{l_2}$ under $R_{2,\mathsf eF',E'}$ lie in the interior of\/ $\mathsf B_2$. The
time of the passage from $\iota_1(q'_1)$ to $\iota_2(q'_2)$ differs from $S_{\mathrm t}$ by
at most $(l_1+l_2+1)\delta$, so it lies in $(S_1,S_2)$, and
$\Phi_{\mathsf eF',E'}(q'_1)=q'_2$. By Lemma~\ref{lem:pv-disc}\,(b) the points $y'^-_l$
converge to the fixed point of $R_{1,\mathsf eF',E'}$ in the box, so the limit $w_1'$ of the
points $x'^-_l$ is the image of this fixed point, and the cycle $\gamma_1'$ of the record is
the cycle of Lemma~\ref{lem:cv-tangent}; the same holds for $\gamma_2'$. By
Lemma~\ref{lem:cv-tangent} for both cycles and by the
computation of the proof of Lemma~\ref{lem:pv-trace}, at $x'=\iota_2(q'_2)$
\[
 E^u_{x'}\cap E^s_{x'}=\R X_{F'}(x')\oplus D\iota_2\bigl(D\Phi(q'_1)T_{q'_1}\mathsf W^u_1\cap
 T_{q'_2}\mathsf W^s_2\bigr),
\]
with the objects of $(\mathsf eF',E')$. The image of $\ell'$ under the derivative of the
flow from $x'^+_0$ to $x'$ lies in this space and is not the line of the field; its
projection is $D\iota_2(\R v')$ with $v'\ne0$ in the intersection, and $[v']$ is close to
$[v_0]$, because the flow over a bounded time, its derivative and the embeddings $\iota_2$
depend continuously on the data. For small $\delta$ the detection property of
Proposition~\ref{prop:pv-P3} applies and gives a zero of $\hat Q_v(\mathsf eF',\cdot,E')$.
\end{proof}

\subsection{Two facts about the systems of Section~\ref{ss:graphs}}\label{ss:cv-unstable}
The strong fibres of Theorem~\ref{thm:fibres} are characterized there by the exponential
approach to a given solution on the graph. For the charts with two eliminations we need the
existence of such a solution, and a description of the tangent spaces of the graph. We use
the notation and the hypotheses of Section~\ref{ss:graphs}.

\begin{lemma}[solutions with a bounded past]\label{lem:cv-unstable}
Assume \ref{N1}--\ref{N3} with $k\ge2$ and $\epsilon\le\epsilon_0$. There is a number
$r_*>0$, depending only on $k$, $M$, $\mu$ and $C_2,\dots,C_{k+2}$, and for every $t_0$ a map
$(c_0,y_0)\mapsto(c',\xi)$ of class $C^1$, defined on the set of the points
$(c_0,y_0)\in\mathsf E_c\times\mathsf E_+$ with\/ $|y_0-Z_+(t_0,c_0)|<r_*$, where $Z_+$ is
the component of $Z$ in\/ $\mathsf E_+$, with the following properties:
$|\xi|\le2Mr_*$; $(c',\xi)=(c_0,0)$ if $y_0=Z_+(t_0,c_0)$; and if
$u(t)=(c(t),y_-(t),y_+(t))$, $t\le t_0$, is a solution of \eqref{eq:nh-system} with
\[
 \sup_{t\le t_0}|y(t)|<\infty,\qquad c(t_0)=c_0,\qquad y_+(t_0)=y_0 ,
\]
then $u(t_0)=\mathsf W^u(t_0,c';\xi)$. In particular, for the solution $V$ on the graph with
the central component $c'$ at the time $t_0$,
\[
 |u(t)-V(t)|\le2M|\xi|\,e^{-\mu_1(t_0-t)}\qquad(t\le t_0).
\]
The same holds for the solutions with a bounded future, with\/ $\mathsf W^s$ and $y_-$.
\end{lemma}

\begin{proof}
\emph{Uniqueness.} Let $u$ and $\bar u$ be two solutions on $(-\infty,t_0]$ with bounded
components $y$ and with the same components $c$ and $y_+$ at the time $t_0$. As in the proof
of Theorem~\ref{thm:graph}, the boundedness of $y_-$ in the past gives
\[
 y_-(t)=\int_{-\infty}^te^{(t-\tau)L_-}R_-(\tau,u(\tau))\,d\tau ,
\]
and the formula of variation of constants on $[t,t_0]$ gives
\[
 y_+(t)=e^{(t-t_0)L_+}y_+(t_0)-\int_t^{t_0}e^{(t-\tau)L_+}R_+(\tau,u(\tau))\,d\tau,\qquad
 c(t)=c(t_0)-\int_t^{t_0}R_c(\tau,u(\tau))\,d\tau .
\]
Let $\Delta=u-\bar u$. Its components in\/ $\mathsf E_\pm$ are bounded, and by \ref{N2} and
the lemma of Gronwall its central component grows at most like $e^{\epsilon(t_0-t)}$ as
$t\to-\infty$; so the norm $\|\Delta\|=\sup_{t\le t_0}e^{-\mu_0(t_0-t)}|\Delta(t)|$ is finite.
Subtracting the equations for $u$ and $\bar u$, using\/
$|R(\tau,u)-R(\tau,\bar u)|\le\epsilon|\Delta|$ and estimating the three integrals as in
\eqref{eq:K-norm}, with the bounds $M/(\mu-\mu_0)$, $M/(\mu+\mu_0)$ and $1/\mu_0$, we obtain
$\|\Delta\|\le\frac12\|\Delta\|$, because $\epsilon/\mu_0\le\frac14$ and
$2M\epsilon/(\mu-\mu_0)\le\frac1{38}$. Hence $\Delta=0$.

\emph{The norms.} The graph and the fibres are defined by conditions which do not change
when the norms of\/ $\mathsf E_\pm$ are replaced by equivalent ones. With the norms
$\sup_{t\ge0}e^{\mu t}|e^{tL_-}y_-|$ and $\sup_{t\ge0}e^{\mu t}|e^{-tL_+}y_+|$, which lie
between the given norms and $M$ times them, \ref{N1} holds with $M=1$, the bound $\epsilon$
for $D_uR$ is multiplied at most by $M$, so that it is at most $\mu/(16(k+3))$, and the
numbers $C_j$ are multiplied by powers of $M$. We prove the assertion for these norms, with
$Mr_*$ in place of $r_*$ in the hypothesis; this gives the lemma.

\emph{Existence of the fibre.} Let $M=1$. For $c'\in\mathsf E_c$ and $\xi\in\mathsf E_+$ let
\[
 \mathsf W^u(t_0,c';\xi)=\bigl(c'+a(c',\xi),\ Z_-(t_0,c')+b(c',\xi),\ Z_+(t_0,c')+\xi\bigr).
\]
By Theorem~\ref{thm:fibres}\,(b), in the reversed time, $a$ is of class $C^2$, $a(c',0)=0$,
the derivative of $a$ with respect to $\xi$ is bounded by $8\epsilon/\mu\le\frac18$, and the
second derivatives of $a$ on the set\/ $\{|\xi|\le1\}$ are bounded by a constant $C_a$ which
depends only on $k$, $\mu$ and the numbers $C_j$; hence the derivative of $a$ with respect
to $c'$ is bounded by $C_a|\xi|$ for\/ $|\xi|\le1$. The function $Z_+$ is of class $C^1$ in
$c$, with the Lipschitz constant $2\epsilon/\mu\le\frac1{32}$. Let
$r_*\le\min\{\frac12,1/(4C_a)\}$; then $|\xi|\le\frac{33}{32}r_*<1$ wherever $a$ is
evaluated below. For $(c_0,y_0)$ as in the statement we
look for $c'$ with
\[
 c'=c_0-a\bigl(c',\,y_0-Z_+(t_0,c')\bigr) .
\]
On the ball\/ $|c'-c_0|\le r_*$ we have\/ $|y_0-Z_+(t_0,c')|\le\frac{33}{32}r_*$, so the
right-hand side differs from $c_0$ by at most $\frac18\cdot\frac{33}{32}r_*<r_*$, and its
Lipschitz constant in $c'$ is at most $\frac{33}{32}C_ar_*+\frac18\cdot\frac1{32}<\frac12$.
Thus it is a contraction of the ball, with a fixed point $c'$, which is a function of class
$C^1$ of $(c_0,y_0)$ by the implicit function theorem; we put $\xi=y_0-Z_+(t_0,c')$. Then\/
$|\xi|\le2r_*$, and $c'=c_0$, $\xi=0$ if $y_0=Z_+(t_0,c_0)$. The point\/
$\mathsf W^u(t_0,c';\xi)$ has the components $c_0$ and $y_0$ in\/
$\mathsf E_c\times\mathsf E_+$. The solution $\bar u$ through this point approaches the
solution $V$ exponentially in the past, so its component $y$ is bounded for $t\le t_0$,
because\/ $|Z|\le2\varrho/\mu$. By the uniqueness, $u=\bar u$. The estimate is that of
Theorem~\ref{thm:fibres}\,(a).
\end{proof}

\begin{lemma}[tangent spaces of the graph]\label{lem:cv-center}
Assume \ref{N1}--\ref{N3} with $\epsilon\le\epsilon_0$. Let $V(t)=(c(t),Z(t,c(t)))$,
$t\in\R$, be a solution lying on the graph, and let $\delta=(\delta_c,\delta_y)$ be a
solution, defined for all $t$, of the equation in variations along $V$,
\begin{equation}\label{eq:cv-variations}
 \dot\delta=(0\oplus L_-\oplus L_+)\,\delta+D_uR(t,V(t))\,\delta .
\end{equation}
The following properties are equivalent:
\begin{enumerate}[label=\textup{(\roman*)},leftmargin=*]
\item $\delta_y(t)=D_cZ(t,c(t))\,\delta_c(t)$ for all $t$, that is, $\delta(t)$ is tangent to
the graph;
\item this equality holds for one $t$;
\item $\sup_te^{-\mu_0|t|}\,|\delta_y(t)|<\infty$.
\end{enumerate}
The solutions with these properties satisfy\/
$|\delta(t)|\le2e^{2\epsilon|t-t_0|}|\delta_c(t_0)|$ for all $t$, $t_0$.
\end{lemma}

\begin{proof}
For $\delta^0\in\mathsf E_c$ and $t_0\in\R$ let $u_\varepsilon$ be the solution on the graph
with the central component $c(t_0)+\varepsilon\delta^0$ at the time $t_0$. By the
invariance of the graph, $u_\varepsilon(t)=(c_\varepsilon(t),Z(t,c_\varepsilon(t)))$; the
solutions of \eqref{eq:nh-system} are of class $C^1$ in the initial data, and $Z$ is of
class $C^1$ in $c$. Hence the derivative of $u_\varepsilon$ with respect to $\varepsilon$ at
$\varepsilon=0$ is a solution of \eqref{eq:cv-variations} of the form
$(\delta_c(t),D_cZ(t,c(t))\delta_c(t))$ with $\delta_c(t_0)=\delta^0$. Its central component
satisfies a linear equation whose matrix is bounded by
$\epsilon(1+\|D_cZ\|)\le2\epsilon$, because\/ $\|D_cZ\|\le2M\epsilon/\mu\le1$; so
$|\delta_c(t)|\le e^{2\epsilon|t-t_0|}|\delta^0|$, and
$|\delta_y(t)|\le|\delta_c(t)|$. Since $2\epsilon\le2\epsilon_0\le\mu_0$, this solution has
the property (iii). Thus (ii) implies (i), by the uniqueness of the solution of
\eqref{eq:cv-variations} with a given value at the time $t$, and (i) implies (iii) and the
estimate. The system \eqref{eq:cv-variations} is of the form \eqref{eq:nh-system}, with the
linear function $D_uR(t,V(t))\delta$ in the role of $R$; it satisfies \ref{N1} and \ref{N2}
with the same $M$, $\mu$, $\epsilon$ and with $C_j=0$ \textup{(}not \ref{N3} in general, since
$\delta_c$ is unbounded\textup{)}, and the proof of Theorem~\ref{thm:graph}\,(a), the
contraction \eqref{eq:LP}, uses only \ref{N1} and \ref{N2}. By this assertion for the linear
system, a solution with the property (iii) is
determined by its central component at one time; so it coincides with the solution
constructed above which has the same central component at this time, and (iii) implies (i).
\end{proof}

\subsection{The chart of a nearby system and the frozen chart}\label{ss:cv-compare}
In this subsection a \emph{centre} is fixed: a pair $(F_0,E_0)\in\mathbf P$, an admissible
system of passages for\/ $\mathfrak r^\varrho$ on $\Lambda_{F_0,E_0}$, and one of its twist
charts\/ $\mathfrak T_0$ with a ring\/ $\fA_0$. The chart is of one of four \emph{kinds}: a
twist chart of\/ $\Reg_{F_0,E_0}$ obtained by Proposition~\ref{prop:ring-normal}; one
obtained by Proposition~\ref{prop:ring-family}; a fold chart with a fold ring; or a twist
chart on a restricted chart. We denote by $q$ the number of the pairs of the chart in which
the passage is considered, as in Section~\ref{ss:sl-setting}: $q=n-1$ for the first three
kinds, and $q$ is the number of the pairs of the restricted chart for the fourth. By
Remarks~\ref{rem:pb-times}, \ref{rem:pb-classes} and by the conditions \ref{O12}--\ref{O14}
it satisfies the hypotheses of Proposition~\ref{prop:pb-twist}, respectively of
Proposition~\ref{prop:pb-nested}, including the injectivity of the frames which is required
there and in Lemmas~\ref{lem:pb-ring} and~\ref{lem:pb-fibre} \textup{(}for the families, the
map $\Phi$ of Lemma~\ref{lem:ring-floquet} has the period one in $Y$ and is injective, because
the cycles of the families have no negative real multipliers,
Lemma~\ref{lem:ring-floquet}(d) and Proposition~\ref{prop:ring-family}\textup{)}. Let\/
$\hat U\times J$ be the neighbourhood of these propositions. For $F$ in the sector with
$\mathsf eF\in\hat U$ and for $E\in J$ we write
\[
 \Xi^\flat=\Xi_{\mathsf eF,E},\quad\imath^\flat=\imath_{\mathsf eF,E},\quad
 f^\flat=f_{\mathsf eF,E},\quad\varphi^\flat,\quad\mathsf W^{s,u}_\flat,\quad
 w^\pm_\flat,\quad\pi^\pm_\flat
\]
for the objects of the frozen chart and of its germs at $(\mathsf eF,E)$; the frozen chart
is a twist chart of\/ $\Reg_{F,E}$ of the same kind, with the same interval\/ $\mathsf P$,
the same numbers $\mu_f$, $r_f$, and the same constant $C_f$ in the first part of \ref{T4r}
\textup{(}Proposition~\ref{prop:pb-twist}(a)\textup{)}, which is the only part of \ref{T4r}
used for it below. The objects of the centre carry the index $0$.

\emph{Clocks.} The reduced chart of\/ $\mathfrak T_0$ \textup{(}for a restricted chart, its
first chart\textup{)} lies over the domain of one clock chart $M$, and the time $s$ of\/
$\mathfrak T_0$ and the angle $t$ of the clock are related by $t=\kappa s$, where $\kappa>0$
and $N_{\rm c}=\kappa d$ is an integer \textup{(}Remark~\ref{rem:pb-times}; for a restricted
chart $\kappa=\kappa_1\kappa_2$ in the notation of Proposition~\ref{prop:pb-nested}, and
$\kappa_2'=0$\textup{)}. There is no additive constant in this relation: $\kappa_0=0$ for
all the charts of Remark~\ref{rem:pb-times}; this is used in Lemma~\ref{lem:cv-ring}\,(a).
We call $M$ and $N_{\rm c}$ the \emph{clock data} of the chart. The
numbers
\[
 \lambda(\mathfrak T_0)=\mu_f/\kappa,\qquad\lambda^{(1)}(\mathfrak T_0)=\mu^{(1)}/\kappa_1
\]
are its \emph{exponents}: the number of \ref{T4r} per unit of the angle of the clock, and,
for a restricted chart only, the exponent $\mu^{(1)}$ of \ref{N1} for the first elimination
per unit of this angle. By condition \ref{O15},
$\lambda^{(1)}\ge\lambda$. For a point $p$ of a level, in the domain of the clock chart, and
for $u\in\R$ we denote by $p[u]$ the point of the orbit of $p$ at which the lifted angle of
the clock has increased by $u$; it is defined as long as the orbit stays in the domain of
the clock chart, where the angle of the clock increases along the orbits
\textup{(}\eqref{eq:pb-level-form}\textup{)}, and $(F,p,u)\mapsto p[u]$ is continuous. The
slices of the chart are parts of the hypersurfaces on which the angle of the clock is
constant. We fix a Riemannian distance $\dist$ on\/ $\T^n\times\R^n$.

\emph{Physical rings.} For a twist chart\/ $\mathfrak T$ with a ring\/ $\fA$ we put
\[
 K_0(\mathfrak T,\fA)=\Xi\bigl(\imath(\{0\}\times\fA)\bigr),\qquad
 K(\mathfrak T,\fA)=\bigl\{p[u]:\ p\in K_0(\mathfrak T,\fA),\ 0\le u\le N_{\rm c}\bigr\}.
\]
By \ref{T2r} and by the invariance of the ring under the step, $K$ is a compact invariant
subset of the level, the image under\/ $\Xi\circ\imath$ of the suspension of the ring, and
$\Xi(\imath(s,x))[u]=\Xi(\imath(s+u/\kappa,\varphi_{s+u/\kappa,s}(x)))$ for $x$ in the
suspension.

\begin{definition}\label{def:cv-comparable}
Let $\delta>0$. A twist chart\/ $\mathfrak T'$ of an admissible system of passages for\/
$\mathfrak r^\varrho$ on a level $\Lambda_{F,E}$, $(F,E)\in\mathbf P$, with a ring\/ $\fA'$,
is \emph{$\delta$-comparable} with $(\mathfrak T_0,\fA_0)$ if\/
$\|F-F_0\|_X<\delta$, $|E-E_0|<\delta$, the chart\/ $\mathfrak T'$ is of the same kind, has
the same number $q$ of pairs and the same clock data as\/ $\mathfrak T_0$, every point of $K_0(\mathfrak T',\fA')$ is at a
distance less than $\delta$ from $K_0(\mathfrak T_0,\fA_0)$, and the exponents of\/
$\mathfrak T'$ differ from those of\/ $\mathfrak T_0$ by less than $\delta$.
\end{definition}

The objects of\/ $\mathfrak T'$ carry a prime; its time is $s'$, with $t=\kappa's'$ and
$\kappa'd'=N_{\rm c}$, and $\lambda'=\lambda(\mathfrak T')$.

\begin{lemma}[the ring in the frozen chart]\label{lem:cv-ring}
There is $\delta_1>0$ such that for every $(\mathfrak T',\fA')$ on a level $\Lambda_{F,E}$
which is $\delta_1$-comparable with $(\mathfrak T_0,\fA_0)$ we have $\mathsf eF\in\hat U$,
$E\in J$, $\frac34\lambda'\ge\frac12\lambda$, for a restricted chart
$\lambda'^{(1)}\le2\lambda^{(1)}$, and:
\begin{enumerate}[label=\textup{(\alph*)},leftmargin=*]
\item There is exactly one map\/ $\Phi:\fA'\to\T\times\mathsf P$ with
\[
 \Xi'\bigl(\imath'(0,x)\bigr)=\Xi^\flat\bigl(\imath^\flat(0,\Phi(x))\bigr)\qquad(x\in\fA') .
\]
It is continuous and injective, $\Phi\circ f'=f^\flat\circ\Phi$, and for $x\in\fA'$ and
$u\in\R$ the point $\Xi'(\imath'(0,x))[u]$ is
$\Xi^\flat(\imath^\flat(u/\kappa,\varphi^\flat_{u/\kappa,0}(\Phi(x))))$. In particular the
times of the two charts, multiplied by $\kappa'$ and by $\kappa$, define the same function
on $K(\mathfrak T',\fA')$ with values in\/ $\R/N_{\rm c}\Z$.
\item The restriction of\/ $\Phi$ to\/ $\Int\fA'$ is a diffeomorphism of class $C^3$ onto
an open set, and\/ $\Phi^*\omega=c_\Phi\,\omega$ with a constant $c_\Phi\ne0$.
\end{enumerate}
\end{lemma}

\begin{proof}
The map\/ $\mathsf e:X\to Y$ is continuous, so the first assertions hold for small
$\delta_1$; for the inequalities between the exponents we take $\delta_1\le\lambda/3$, so that
$\frac34\lambda'\ge\frac34(\lambda-\delta_1)\ge\frac12\lambda$, and for a restricted chart
also $\delta_1\le\lambda^{(1)}$, so that $\lambda'^{(1)}\le\lambda^{(1)}+\delta_1\le
2\lambda^{(1)}$. Let\/ $\mathsf S_0$ be the image under $\imath_0$ of the suspension of\/
$\fA_0$.
It is a compact set, invariant under the system of the chart, and since\/ $\fA_0$ is a
compact subset of\/ $\T\times\mathsf P$, it is contained in the interior of the
intersection of the unmodified region\/ $\mathsf R^\circ$ with the tube
\textup{(}for a restricted chart: its image under the map\/ $\imath_{1,0}\circ\Theta$ lies
in the interior of\/ $\mathsf R_1^\circ$, and it lies in the interior of the intersection
of\/ $\mathsf R_2^\circ$ with the tube\textup{)}. Let $O$ be a compact neighbourhood of\/
$\mathsf S_0$ with the same property. The maps\/ $\Xi_{\hat F,E}=\ell_{\hat F,E}\circ\Psi$
depend continuously on $(\hat F,E)$, uniformly on $O$, and\/ $\Psi(O)$ contains a
neighbourhood of\/ $\Psi(\mathsf S_0)$; hence there is $\epsilon_O>0$ such that, for
$(\mathsf eF,E)$ near the centre, every point of $\Lambda_{F,E}$ at a distance less than
$\epsilon_O$ from $K(\mathfrak T_0,\fA_0)$ lies in\/ $\Xi^\flat(O)$ \textup{(}for a
restricted chart, in the image under the first frozen chart of a compact subset of the
interior of\/ $\mathsf R_1^\circ$\textup{)}. By the continuity of $p[u]$ in $(F,p,u)$ on compact sets, for small
$\delta_1$ every point of $K'=K(\mathfrak T',\fA')$ is at a distance less than $\epsilon_O$
from $K(\mathfrak T_0,\fA_0)$. Thus $K'$ is an invariant set contained in\/
$\Xi^\flat(O)$. By Lemma~\ref{lem:pb-ring}\,(b) every orbit in $K'$ is the image under\/
$\Xi^\flat\circ\imath^\flat$ of a solution of the frozen restricted system with values in\/
$\T\times\mathsf P$; for a restricted chart we apply Lemma~\ref{lem:pb-ring}\,(c) and
Proposition~\ref{prop:pb-nested}\,(d), the map\/ $\Theta$ being injective on a neighbourhood
of\/ $\mathsf R_2^\circ$ \textup{(}see the beginning of this subsection\textup{)}: the orbit
lies in the image of the first frozen graph, its coordinates on this graph lie in the image
under\/ $\Theta$ of a compact subset $O^\flat$ of the interior of the intersection of\/
$\mathsf R_2^\circ$ with the tube, close to $O$, by the continuity of the first frozen graph
and of its canonization, and so it is the image of a solution of the restricted system of the
frozen twist chart. For a chart of\/ $\Reg$ we put $O^\flat=O$.

(a) Let $x\in\fA'$ and $p=\Xi'(\imath'(0,x))$. By the preceding step
$p=\Xi^\flat(\imath^\flat(s,y))$ with $y\in\T\times\mathsf P$. The angle of the clock at $p$
is zero, so $\kappa s$ is an integer, that is, $s$ is a multiple of $d/N_{\rm c}$ modulo $d$;
and $p$ is at a distance less than $\delta_1$ from a point of $K_0(\mathfrak T_0,\fA_0)$,
whose preimage under\/ $\Xi_0$ has the time zero, so for small $\delta_1$ the time $s$ is
close to zero modulo $d$. Hence $s=0$, and we put\/ $\Phi(x)=y$. The map\/
$\Xi^\flat\circ\imath^\flat(0,\cdot)$ is injective, because\/ $\imath^\flat$ is an embedding
and\/ $\Xi^\flat$ is injective \textup{(}for a restricted chart, on the sets in
question\textup{)}; so\/ $\Phi$ is unique and injective. It is continuous: by the preceding
step the points $\imath^\flat(0,\Phi(x))$ lie in the compact set $O^\flat$, on which\/
$\Xi^\flat$ is injective and continuous, hence a homeomorphism onto its image, so
$\imath^\flat(0,\Phi(x))=(\Xi^\flat|_{O^\flat})^{-1}(\Xi'(\imath'(0,x)))$ depends continuously
on $x$, and\/ $\imath^\flat(0,\cdot)$ is an embedding. The formula for $p[u]$ is the statement
that the orbit of $p$ is
the image of the solution of the frozen restricted system through $(0,\Phi(x))$, and that
$t=\kappa s$. For $u=N_{\rm c}$ it gives $p[N_{\rm c}]=\Xi^\flat(\imath^\flat(0,f^\flat(
\Phi(x))))$, while $p[N_{\rm c}]=\Xi'(\imath'(d',f'(x)))=\Xi'(\imath'(0,f'(x)))$ by
\ref{T2r}; thus\/ $\Phi\circ f'=f^\flat\circ\Phi$. By the two formulas for $p[u]$, the point
$p[u]$ has the time $u/\kappa'$ in the chart\/ $\mathfrak T'$ and the time $u/\kappa$ in the
frozen chart.

(b) The map $G=\Xi^\flat\circ\imath^\flat(0,\cdot)$ is an injective immersion of class
$C^3$ of\/ $\T\times\mathsf P$ into the level, and $g=\Xi'\circ\imath'(0,\cdot)$ is an
injective immersion of class $C^3$ of\/ $\T\times\mathsf P'$, with $g=G\circ\Phi$ on\/ $\fA'$.
Let $x\in\Int\fA'$. The point $\Phi(x)$ has a neighbourhood $V$ in\/ $\T\times\mathsf P$ on
which $G$ is an embedding onto an embedded $C^3$ surface $G(V)$, and by the continuity of\/
$\Phi$ a neighbourhood of $x$ in\/ $\Int\fA'$ is mapped by $g$ into $G(V)$; there
$\Phi=(G|_V)^{-1}\circ g$ is of class $C^3$, with an injective derivative. Hence\/ $\Phi$ is
on\/ $\Int\fA'$ an injective immersion of class $C^3$ between surfaces, that is, a
diffeomorphism onto an open set. By
\eqref{eq:ring-reduced} and \ref{T1r}, on the section $s=0$ of the graph the pull-back of
$d\lambda$ under\/ $\Xi\circ\imath(0,\cdot)$ is $c\,\sigma\,\omega$; this holds for both
charts, with their constants \textup{(}for a restricted chart the constant is the product
$c_1c_2$ of Proposition~\ref{prop:pb-nested}\textup{)}. Therefore
$c'\sigma'\omega=g^*d\lambda=\Phi^*(c\,\sigma\,\omega)$.
\end{proof}

Let now\/ $\mathsf G$ be a meeting germ of\/ $\mathfrak T_0$ at the centre
\textup{(}Definition~\ref{def:sl-germ}; for an arrow, an arrow germ of
Definition~\ref{def:sl-arrow-germ}, with the two charts\textup{)}, with the base point $w_0$,
the time $s_0$, the times $t_0^\mp=s_0\mp\tau_0^\mp$, the indices $n_0^\mp$ and the balls
$B^\mp$. A \emph{compact set of meetings served by\/ $\mathsf G$} is a compact subset\/
$\mathsf M$ of the lifted space such that every $w_*\in\mathsf M$ is a point of the lifted
meeting set of the passage of the germ, with both labels in\/ $\fA_0$, the solution through
$w_*$ reaches the slice of the time $s_0$ at a point\/ $\mathbb H(w_*)$ near $w_0$, and
\[
 \mathbb H(w_*)=w^-_0(y^-_*)=w^+_0(y^+_*),\qquad y^\mp_*=(x^\mp_*,\xi^\mp_*)\in B^\mp .
\]
For instance\/ $\mathsf M=\{w_0\}$, if the labels of $w_0$ lie in the ring. For
$w_*\in\mathsf M$ we put $x_*=\Xi_0(w_*)$, $\hat u_*=\kappa\,s(w_*)$, and we let
$b^\mp_*=\Xi_0(\imath_0(s(w_*),\cdot))$ be the points of $K(\mathfrak T_0,\fA_0)$ which
correspond to the bases of $w_*$ at the time of $w_*$; so $x_*[\mp u]$ lies on a strong
fibre with the base $b^\mp_*[\mp u]$ for $u\ge\kappa\tau_{\max}$.

\begin{lemma}[capture of the meetings]\label{lem:cv-meeting}
Let\/ $\mathsf M$ be a compact set of meetings served by\/ $\mathsf G$. For every $C\ge1$
and $\epsilon>0$ there is $\delta_2\in(0,\delta_1]$ with the following property. Let
$(\mathfrak T',\fA')$ on $\Lambda_{F,E}$ be $\delta_2$-comparable with
$(\mathfrak T_0,\fA_0)$, let $w_*\in\mathsf M$, and let $x\in\Lambda_{F,E}$,
$b^-,b^+\in K(\mathfrak T',\fA')$ be points with
\begin{equation}\label{eq:cv-tracking}
 \dist(x,x_*)<\delta_2,\qquad\dist(b^\mp,b^\mp_*)<\delta_2,\qquad
 \dist\bigl(x[\mp u],b^\mp[\mp u]\bigr)\le C\,e^{-\frac34\lambda'u}\quad(u\ge0).
\end{equation}
Then there is a number $u_x$ with\/ $|u_x-(\kappa s_0-\hat u_*)|<\epsilon$ such that
$x[u_x]=\Xi^\flat(w)$ for a point $w$ of the slice of the time $s_0$, and
\[
 w=w^-_\flat(y^-)=w^+_\flat(y^+),\qquad y^\mp=(x^\mp,\xi^\mp)\in B^\mp,\qquad
 |y^\mp-y^\mp_*|<\epsilon ;
\]
the bases are $\Xi^\flat(\imath^\flat(t_0^\mp,x^\mp))=b^\mp[u_x\mp\kappa\tau_0^\mp]$, and
the frozen labels of $w$ are given by
\begin{equation}\label{eq:cv-labels}
 \Xi^\flat\bigl(\imath^\flat(0,\pi^\mp_\flat(w))\bigr)
 =b^\mp\bigl[u_x-\kappa s_0+n_0^\mp N_{\rm c}\bigr] .
\end{equation}
If the times of the two charts agree at $x$ in the sense that $x=\Xi'(w')$ with\/
$|\kappa's'(w')-\hat u_*|<\delta_2$ for a lifted point $w'$ whose orbit lies in the domain
of\/ $\mathfrak T'$ for all the times up to that of the point $x[u_x]$ and approaches the
suspension of the ring in the past, then
$u_x=\kappa s_0-\kappa's'(w')$.
\end{lemma}

\begin{proof}
We consider the past side; the future side is treated in the same way. By the definition of
the germ and by \ref{T4r} with the time reversed, for $w_*\in\mathsf M$ the solution
through\/ $\mathbb H(w_*)$ lies at the times $s\le t_0^-$ on strong unstable fibres with
the parameters\/ $|\xi|\le C_f|\xi^-_*|<r_f$ and with the bases in\/ $\mathsf S_0$. The
closure\/ $\Gamma^-$ of the union over\/ $\mathsf M$ of these half-orbits is a compact
subset of the interior of\/ $\mathsf R^\circ$, because the fibres with\/ $|\xi|\le r'<r_f$
over the bases of a compact set form a compact subset of the open set in which the fibres
lie \textup{(}Section~\ref{ss:vi-sections}\textup{)}, and\/ $\mathsf M$ is compact. For a
restricted chart the whole orbits of the points of\/ $\mathsf M$ lie on the first graph, in
a compact subset of the interior of\/ $\mathsf R_1^\circ$ \textup{(}they are orbits of the
restricted chart, and they approach\/ $\mathsf S_0$ in both directions\textup{)}.

Let $(\mathfrak T',\fA')$, $w_*$, $x$, $b^\mp$ be as in the statement, and let
$\beta=\frac34\lambda'\ge\frac12\lambda$. By Lemma~\ref{lem:cv-ring} the orbits of $b^\mp$
lie in the image of the frozen graph. We choose $T$ so large that $Ce^{-\beta T}$ is small,
and then $\delta_2$ so small that the arcs of the orbit of $x$ with\/ $|u|\le T$ are close
to the corresponding arcs of the orbit of $x_*$; for\/ $|u|\ge T$ the points $x[\mp u]$ are
within $Ce^{-\beta T}$ of $K(\mathfrak T',\fA')$. The angle of the clock at $x[u]$,
$u=\kappa s_0-\hat u_*$, is close to that of the slice of the time $s_0$, and it increases
along the orbit with a velocity bounded from below; so there is $u_x$ as in the statement
with $x[u_x]=\Xi^\flat(w)$, $w$ in this slice and close to\/ $\mathbb H(w_*)$
\textup{(}we take $\epsilon+\delta_2<1$\textup{)}. As in the proof of
Lemma~\ref{lem:cv-ring}, the points $x[u]$ with $u\le u_x-\kappa\tau_0^-$ lie in the image
under\/ $\Xi^\flat$ of a compact neighbourhood of\/ $\Gamma^-\cup O$ in the interior of\/
$\mathsf R^\circ$: for $|u|\le T$ they are close to the points of the half-orbit of\/
$\mathbb H(w_*)$, and for larger $|u|$ they are close to $K(\mathfrak T',\fA')\subset
\Xi^\flat(O)$. For a restricted chart the whole orbit of $x$ lies in the image of the
interior of\/ $\mathsf R_1^\circ$ under the first frozen chart, hence, by
Lemma~\ref{lem:pb-ring}\,(c) \textup{(}part (b) for the first datum\textup{)}, in the image of
the first frozen graph, and its points are images of points of the domain of the frozen
restricted chart which are close to the corresponding points of the orbit of $w_*$; in this
case\/ $\Xi^\flat$ denotes the frozen restricted chart, composed with the map\/ $\Theta$.

The orbits of $x$ and of $b^-$, parametrized by the angle of the clock, satisfy the
hypothesis of Lemma~\ref{lem:pb-fibre}\,(d) at the point $x[u_x-\kappa\tau^-_0]$, with the
rate $\beta\ge\mu_f/(2\kappa)$; for a restricted chart we use the physical form of
Lemma~\ref{lem:pb-fibre}\,(e) for the second datum, the two orbits being orbits of the frozen
restricted chart: the map\/ $\Theta$ is injective on a neighbourhood of\/
$\overline{\mathsf R_2^\circ}$ \textup{(}see the beginning of this subsection\textup{)}, and
the clock relation is $t=\kappa s$ with $\kappa=\kappa_1\kappa_2$ in the time $s$ of the twist
chart \textup{(}paragraph \emph{Clocks}\textup{)}. Hence the preimage of this
point lies on the fibre of the cut-off system at the time $t_0^-$ whose base is the
preimage of $b^-[u_x-\kappa\tau^-_0]$, a point $\imath^\flat(t_0^-,x^-)$ with $x^-\in\T\times
\mathsf P$. By Theorem~\ref{thm:fibres}\,(a) the parameter $\xi^-$ of a point on a fibre is
the component in the unstable space of the difference between the point and the base; so
$\xi^-$ and, by the continuity of the frozen embedding and of its inverse in all the
variables, also $x^-$ are close to $\xi^-_*$ and $x^-_*$. Since $B^-$ is open and\/
$\mathsf M$ is compact, $y^-=(x^-,\xi^-)\in B^-$ and\/ $|y^--y^-_*|<\epsilon$ for small
$\delta_2$. As the fibres of the frozen twist chart are those of the cut-off system, the
preimage of $x[u_x-\kappa\tau_0^-]$ is\/ $\mathsf W^u_\flat(t_0^-,y^-)$, and
$w=w^-_\flat(y^-)$ by the definition of the frozen side. The label is
$\pi^-_\flat(w)=\varphi^\flat_{n_0^-d,t_0^-}(x^-)$, and by Lemma~\ref{lem:cv-ring}\,(a) the
point $\Xi^\flat(\imath^\flat(n_0^-d,\pi^-_\flat(w)))$ is the point of the orbit of the base
at which the angle of the clock has increased by $\kappa(n_0^-d-t_0^-)$; this is
\eqref{eq:cv-labels}, because\/ $\imath^\flat$ has the period $d$ in the time.

For the last assertion, the times of\/ $\mathfrak T'$ and of the frozen chart, multiplied by
$\kappa'$ and $\kappa$, are two continuous functions with values in\/ $\R/N_{\rm c}\Z$ on
the part of the orbit of $x$ up to the point $x[u_x]$ which lift the angle of the clock; so
their difference is a
constant multiple of $1$. They coincide on $K(\mathfrak T',\fA')$ by
Lemma~\ref{lem:cv-ring}\,(a), and the orbit approaches this set; hence they coincide on the
orbit, and $\kappa s_0\equiv\kappa's'(w')+u_x$ modulo $N_{\rm c}$. Both sides differ by less
than $\epsilon+\delta_2<N_{\rm c}$, so they are equal.
\end{proof}

We now compare the passages. Let $(\mathfrak T',\fA')$ be $\delta_2$-comparable with
$(\mathfrak T_0,\fA_0)$ and carry a passage of its admissible system, and let $w'$ be a
point of the lifted meeting set of this passage with both labels in\/ $\Int\fA'$. Its
\emph{data} are the point $x=\Xi'(w')$, the number $\hat u=\kappa's'(w')$, and the points
$b^\mp\in K(\mathfrak T',\fA')$ which correspond to its bases at the time of $w'$. The labels
$\pi'_\mp(w')$ read at the index $0$ satisfy
\begin{equation}\label{eq:cv-labels-can}
 \Xi'\bigl(\imath'(0,\pi'_\mp(w'))\bigr)=b^\mp[-\hat u] .
\end{equation}
We say that $w'$ is \emph{captured} by\/ $(\mathsf G,\mathsf M)$ at $w_*\in\mathsf M$ with a
constant $C$ if \eqref{eq:cv-tracking} holds and\/ $|\hat u-\hat u_*|<\delta_2$. Then
Lemma~\ref{lem:cv-meeting} gives a point $w=w^-_\flat(y^-)=w^+_\flat(y^+)$ \textup{(}Figure~\ref{fig:close-pair}(a)\textup{)} with
$u_x=\kappa s_0-\hat u$, and by \eqref{eq:cv-labels}, \eqref{eq:cv-labels-can} and
Lemma~\ref{lem:cv-ring}\,(a)
\begin{equation}\label{eq:cv-label-transfer}
 \pi^\mp_\flat(w)=(f^\flat)^{n_0^\mp}\bigl(\Phi(\pi'_\mp(w'))\bigr)
\end{equation}
as points of\/ $\T\times\mathsf P$ \textup{(}Figure~\ref{fig:close-pair}\textup{)}.

\input{figures/fig-close-pair}

\begin{proposition}[transfer]\label{prop:cv-transfer}
In this situation let $w'$ be captured by $(\mathsf G,\mathsf M)$ at $w_*$, and let $w$ be
the corresponding common point of the frozen sides.
\begin{enumerate}[label=\textup{(\alph*)},leftmargin=*]
\item \emph{Kernels.} Let\/ $\mathsf G'$ be a meeting germ of\/ $\mathfrak T'$ at $w'$, at
the centre $(F,E)$, with the kernels $L'^\mp_{w'}$ of its labels. Let\/ $\mathcal T$ be the
map $p\mapsto p[u_x]$ from the hypersurface of the constant angle of the clock through $x$
to that through $x[u_x]$. Then
\[
 D\mathcal T(x)\,D\Xi'(w')\,L'^\mp_{w'}=D\Xi^\flat(w)\,L^\mp_{\flat,w},
\]
where $L^\mp_{\flat,w}$ are the kernels of the labels of the frozen sides at $w$.
\item \emph{Surfaces.} Suppose that the sides of\/ $\mathsf G$ are transverse at the base
point at the centre, that for all $w_*\in\mathsf M$ the point $\Pi(\mathbb H(w_*))$ lies in
the disc $D$ of Lemma~\ref{lem:sl-surface} and $y^\mp_*$ lie in the balls $B'^\mp$ of that
lemma \textup{(}equivalently, $\mathbb H(w_*)=Z_0(\Pi(\mathbb H(w_*)))$\textup{)}, and that
the passage of\/ $\mathfrak T'$ satisfies \ref{M1} at $w'$. Let $Z':D'\to M'$ and $P'^\mp$ be the surface and the labels of\/ $\mathsf G'$,
read at the indices $n'^\mp$, and let $Z_\flat:D\to M$, $P^\mp_\flat$ be the frozen surface
and the frozen labels of\/ $\mathsf G$ at $(\mathsf eF,E)$
\textup{(}Lemma~\textup{\ref{lem:sl-surface})}. Then there are a neighbourhood $D''$ of
$\Pi'(w')$ in $D'$ and a diffeomorphism $\psi$ of class $C^3$ of $D''$ onto a neighbourhood
of\/ $\Pi(w)$ in $D$ such that $\psi(\Pi'(w'))=\Pi(w)$, the point\/
$\Xi^\flat(Z_\flat(\psi(\mathsf u)))$ lies on the orbit of\/ $\Xi'(Z'(\mathsf u))$, and
\[
 P^\mp_\flat\circ\psi=\Phi^\mp\circ P'^\mp\quad\text{on }D'',\qquad
 \Phi^\mp=(f^\flat)^{n_0^\mp}\circ\Phi\circ(f')^{-n'^\mp},
\]
as maps into\/ $\T\times\mathsf P$. The maps\/ $\Phi^\mp$ are diffeomorphisms of class $C^3$
of a neighbourhood of $P'^\mp(\Pi'(w'))$ onto open sets, with
$(\Phi^\mp)^*\omega=c_\Phi\,\omega$.
\end{enumerate}
For an arrow the same holds with the changes listed after the proof.
\end{proposition}

\begin{proof}
(b) For $\mathsf u\in D'$ near $\Pi'(w')$ the point $Z'(\mathsf u)$ is a common point of the
two sides of\/ $\mathsf G'$, close to $w'$, whose labels lie in\/ $\Int\fA'$. By \ref{T4r}
for\/ $\mathfrak T'$ the points $x(\mathsf u)=\Xi'(Z'(\mathsf u))$ and their bases
$b^\mp(\mathsf u)$, which depend continuously on $\mathsf u$, satisfy the third condition
of \eqref{eq:cv-tracking} with the rate $\lambda'$ and with a constant which does not depend
on $\mathsf u$. The orbit of $x=x(\Pi'(w'))$ lies, in the sense of the proof of
Lemma~\ref{lem:cv-meeting}, in the images of the open sets used there, and its closure is
compact; so the same holds for the orbits of $x(\mathsf u)$, for $\mathsf u$ in a
neighbourhood $D''$. The second part of that proof applies, with the rate
$\lambda'\ge\mu_f/(2\kappa)$, and shows that the orbit of $x(\mathsf u)$ meets the image of
the slice of the time $s_0$ at a point $\Xi^\flat(w(\mathsf u))$ with
$w(\mathsf u)=w^-_\flat(y^-(\mathsf u))=w^+_\flat(y^+(\mathsf u))$, where $w(\mathsf u)$ and
$y^\mp(\mathsf u)$ depend continuously on $\mathsf u$ and are equal to $w$, $y^\mp$ for
$\mathsf u=\Pi'(w')$. The points $y^\mp$ are within $\epsilon$ of $y^\mp_*$, which lie in the
open balls $B'^\mp$, and $\Pi(w)$ is close to $\Pi(\mathbb H(w_*))\in D$; since\/
$\mathsf M$ is compact, for small $\epsilon$ in Lemma~\ref{lem:cv-meeting} we have
$y^\mp\in B'^\mp$ and $\Pi(w)\in D$. By the uniqueness in Lemma~\ref{lem:sl-surface}\,(a),
after decreasing $D''$, $w(\mathsf u)=Z_\flat(\psi(\mathsf u))$ with
$\psi(\mathsf u)=\Pi(w(\mathsf u))$. The map
$\mathsf u\mapsto w(\mathsf u)$ is the composition of $Z'$, of\/ $\Xi'$, of the map along the
orbits between two hypersurfaces of constant angles of the clock, and of the inverse of\/
$\Xi^\flat$ on the image of the slice \textup{(}for a restricted chart, of the inverse of the
frozen restricted chart on the image of its slice, which is an embedded submanifold of
class $C^3$ containing the points in question\textup{)}. It is therefore an injective
immersion of class $C^3$ of $D''$ into the surface $M=Z_\flat(D)$, and $\psi$ is a
diffeomorphism of class $C^3$ onto an open set. The identity for the labels is
\eqref{eq:cv-label-transfer} for the points $Z'(\mathsf u)$: this identity was derived for the
points of the lifted meeting set, but its derivation from \eqref{eq:cv-labels},
\eqref{eq:cv-labels-can} and Lemma~\ref{lem:cv-ring}\,(a) uses only the tracking, the base
solutions and the relation $u_x=\kappa s_0-\hat u$ of the last assertion of
Lemma~\ref{lem:cv-meeting}, which hold for the points $Z'(\mathsf u)$ of the sides of\/
$\mathsf G'$ as well \textup{(}with $\hat u=\kappa's'(Z'(\mathsf u))$ and the labels defined by
the base solutions\textup{)}; and the label read at the index
$n'^\mp$ is the image under $(f')^{n'^\mp}$ of the label read at the index $0$
\textup{(}Lemma~\ref{lem:ps-bases}\,(b)\textup{)}. The maps\/ $\Phi^\mp$ are compositions of
the diffeomorphism\/ $\Phi$ of Lemma~\ref{lem:cv-ring}\,(b) with powers of the steps, which
preserve $\omega$ and map the interiors of the rings into themselves.

(a) We consider the past side. Let $\eta\in L'^-_{w'}$. By Lemma~\ref{lem:sl-sides}\,(a) for\/
$\mathsf G'$ there is a curve $\varepsilon\mapsto w'_\varepsilon=w'^-(x'^-,\xi'^-+
\varepsilon\eta_\xi)$ of class $C^1$ in the past side of\/ $\mathsf G'$, with $w'_0=w'$ and
the velocity $\eta$ at $\varepsilon=0$, all of whose points have the same base. By \ref{T4r}
with the time reversed the points $x_\varepsilon=\Xi'(w'_\varepsilon)$ satisfy
\[
 \dist\bigl(x_\varepsilon[-u],b^-[-u]\bigr)\le C''e^{-\lambda'u}\qquad(u\ge0)
\]
with a constant $C''$ independent of $\varepsilon$, and as in (b) their backward orbits from
the time $t_0^-$ lie, for small $\varepsilon$, in the image of the interior of\/
$\mathsf R^\circ$. Let $p_\varepsilon=\mathcal T(x_\varepsilon)$; this is a curve of class
$C^1$ with $p_0=x[u_x]=\Xi^\flat(w)$ and the velocity
$\eta_{\rm p}=D\mathcal T(x)D\Xi'(w')\eta$.

\emph{Charts of\/ $\Reg$.} By Lemma~\ref{lem:pb-fibre}\,(d), applied as in the proof of
Lemma~\ref{lem:cv-meeting}, the point $(\Xi^\flat)^{-1}(p_\varepsilon)$ is
$w^-_\flat(x^-,\xi_\varepsilon)$ with the same $x^-$, the base being unique. Hence the curve
$(\Xi^\flat)^{-1}(p_\varepsilon)$ lies in the frozen side and $\pi^-_\flat$ is constant on
it, so its velocity $D\Xi^\flat(w)^{-1}\eta_{\rm p}$ belongs to $L^-_{\flat,w}$.

\emph{Restricted charts.} The curve $p_\varepsilon$ lies in the image\/ $\mathcal G_1'$ of
the first graph of\/ $\mathfrak T'$. We show first that at the points of the orbit of $x$
the tangent spaces of\/ $\mathcal G_1'$ and of the image\/ $\mathcal G_1^\flat$ of the first
frozen graph coincide. Both are tangent spaces of invariant manifolds along the orbit of
$x$, which lies for all times in the interiors of the unmodified regions of the two first
eliminations; there the two cut-off systems are the system of the level, written in the
coordinates of the two first charts, whose slices are the same hypersurfaces. Let
$v\in T_{x}\mathcal G_1'$ be tangent to the hypersurface of the clock. In the coordinates of
the first chart of\/ $\mathfrak T'$ the solution of the equation in variations with the
initial value $v$ is tangent to the graph, and by Lemma~\ref{lem:cv-center} it grows at
most like $e^{2\epsilon'|s'|}$, where $\epsilon'\le\epsilon_0'$ is the constant of \ref{N2}
for the first elimination of\/ $\mathfrak T'$, of an order $k'\ge k$; here $k=r_1+3=15$ is
the order of the first frozen elimination, while the first eliminations of Parts~VI and~VII
have the orders $r_1^c+3\ge146$ \textup{(}Remark~\ref{rem:pb-orders}\textup{)}, and $2\epsilon_0'\le\mu'_0/2$ with
$\mu_0'=\mu'^{(1)}/(4(k'+3))$. The coordinates of the two first charts on a slice are
related by a diffeomorphism whose derivative and the derivative of whose inverse are
bounded on the compact closure of the orbit. Hence, in the coordinates and in the time $s$
of the first frozen chart, the solution of the equation in variations grows at most like
$C\exp(\frac12\mu_0'\kappa_1|s|/\kappa_1')$, and
\[
 \frac{\mu_0'\,\kappa_1}{2\kappa_1'}=\frac{\kappa_1\lambda'^{(1)}}{8(k'+3)}
 \le\frac{\kappa_1\lambda^{(1)}}{4(k+3)}=\mu_0 ,
\]
because $\lambda'^{(1)}\le2\lambda^{(1)}$ by Lemma~\ref{lem:cv-ring}. By
Lemma~\ref{lem:cv-center}, (iii)$\Rightarrow$(i), for the first frozen cut-off system, $v$ is
tangent to\/ $\mathcal G_1^\flat$. The two tangent spaces have the same dimension, because
the two restricted charts have the same number $q$ of pairs; so they coincide. The same
holds at the other points of the orbit.

Now the whole backward orbit of $p_\varepsilon$ lies, for small $\varepsilon$, in the image of
the interior of the unmodified region of the first frozen elimination, as that of $x$ does,
because both approach the orbit of $b^-$ exponentially; so it is a solution of the first
frozen cut-off system with a bounded component $y$, and $p_0$ lies on the first frozen
graph. By Lemma~\ref{lem:cv-unstable}, whose number $r_*$ can be taken the same for all
$(\mathsf eF,E)$ near the centre, for small $\varepsilon$ the point $p_\varepsilon$ lies on
the strong unstable fibre of the first frozen cut-off system whose base
$\beta_\varepsilon\in\mathcal G_1^\flat$ depends on $\varepsilon$ with the class $C^1$,
$\beta_0=p_0$. The velocity $\eta_{\rm p}$ is tangent to\/ $\mathcal G_1'$, hence to\/
$\mathcal G_1^\flat$; differentiating the equation for $c'$ in the proof of
Lemma~\ref{lem:cv-unstable} at a point of the graph, where $\partial_{c'}a=0$, we see that
the base map has at $p_0$ the derivative which is the identity on the tangent space of the
graph. So the velocity of $\beta_\varepsilon$ at $\varepsilon=0$ is $\eta_{\rm p}$. The
orbit of $\beta_\varepsilon$ approaches that of $p_\varepsilon$ in the past with the rate
$\mu^{(1)}/2$ in the time of the first chart, that is, $\lambda^{(1)}/2\ge\lambda/2$ per
unit of the angle of the clock \textup{(}condition \ref{O15}\textup{)}, and the orbit of
$p_\varepsilon$ approaches that of the base $b^-$ with the rate
$\lambda'\ge\lambda/2$. Therefore the orbit of $\beta_\varepsilon$, which is an orbit of
the frozen restricted chart for small $\varepsilon$, approaches the orbit of $b^-$ with a
rate at least $\mu_f/(2\kappa)$, and by the physical form of Lemma~\ref{lem:pb-fibre}\,(e),
applied as in the proof of Lemma~\ref{lem:cv-meeting}, the point $\beta_\varepsilon$ is the
image of $w^-_\flat(x^-,\xi_\varepsilon)$ with the same $x^-$. As
before, $\eta_{\rm p}\in D\Xi^\flat(w)L^-_{\flat,w}$, where\/ $\Xi^\flat$ is the frozen
restricted chart.

In both cases $D\mathcal T\,D\Xi'L'^-_{w'}\subset D\Xi^\flat L^-_{\flat,w}$; the two spaces
have the dimension $q-1$, and the maps are injective. This proves (a).
\end{proof}

\emph{Arrows.} For an arrow the centre consists of two twist charts\/ $\mathfrak T_{0,1}$,
$\mathfrak T_{0,2}$ of two families of one model chart, with one frame and one frozen
Hamiltonian, of their rings, and of an arrow germ
\textup{(}Definition~\ref{def:sl-arrow-germ}\textup{)}, for which $s_0=0$. Two charts with
rings on a level $\Lambda_{F,E}$ which carry an arrow are $\delta$-comparable with the centre
if each of them is $\delta$-comparable with the corresponding chart of the centre and the
indices $n_-$, $n_+$ of the two arrows coincide. Lemma~\ref{lem:cv-ring} then gives two
maps\/ $\Phi_1$, $\Phi_2$. In Lemma~\ref{lem:cv-meeting} the past side is treated with the
frozen objects and the exponent of the first chart and the future side with those of the
second one; the arcs of the orbits between the fibres and the slice $s=0$ are solutions of
the one frozen system of the common frame, which is defined along them by the condition
\textup{(iv)} of Definition~\ref{def:sl-germ} for the arrow germ, the arc of the base point
lying in the margin set of the frame \textup{(}Definition~\ref{def:sl-arrow-germ}\textup{)}.
The certified meetings of an arrow lie
in the slice of the time zero of its
charts, so $\hat u=0$, and the last assertion of the lemma gives $u_x=0$. The labels of an
arrow are read at the indices $n_-$, $n_+$ in both systems, so
\eqref{eq:cv-label-transfer} takes the form $\pi^-_\flat(w)=\Phi_1(\pi'_-(w'))$,
$\pi^+_\flat(w)=\Phi_2(\pi'_+(w'))$, without steps. The compact sets of meetings are subsets
of\/ $\pi_-^{-1}(\mathcal D')$ for a small open set\/ $\mathcal D'$ of the centre, and the
property of the small sets \textup{(}Section~\ref{ss:vi-sections}\textup{)} is used in place
of Lemma~\ref{lem:vi-separation}\,(a). With these changes the proofs of
Lemma~\ref{lem:cv-meeting} and of Proposition~\ref{prop:cv-transfer} apply, each side being
considered in its chart.

We shall use the comparison in the following pointwise form.

\begin{corollary}[the branch]\label{cor:cv-branch}
Let\/ $\mathsf G$ be a meeting germ of the centre as in Lemma~\textup{\ref{lem:wo-germ}},
with the base point in a regular chart\/ $\mathcal U$, the disc $D_{\mathsf G}$ and the
branch germ $S^{\mathsf G}$, and let\/ $\mathsf M\subset\mathcal U$ be a compact set of
meetings whose labels $\pi_-$ lie in $D_{\mathsf G}$; it is served by\/ $\mathsf G$. For
every $C\ge1$ and $\epsilon_1>0$ there is $\delta_3>0$ such that the following holds. Let $(\mathfrak T',\fA')$ be
$\delta_3$-comparable with $(\mathfrak T_0,\fA_0)$ and carry a passage or a fold passage
which satisfies \ref{M1} and has the tracking constant $C$ \textup{(}see \eqref{eq:cv-C}
below\textup{)}, with a regular chart\/ $\mathcal U'$ in a member of the cover and its branch
$S'=\pi'_+\circ(\pi'_-|_{\mathcal U'})^{-1}$, and let $w'\in\mathcal U'$ be captured by
$(\mathsf G,\mathsf M)$ at $w_*$ with the constant $C$, with $\delta_3$ in place of
$\delta_2$. Then, with $z'=\pi'_-(w')$ and $z_*=\pi_-(w_*)$:
\begin{enumerate}[label=\textup{(\alph*)},leftmargin=*]
\item $\Phi(z')\in D_{\mathsf G}$, the distances from\/ $\Phi(z')$ to $z_*$ and from\/
$\Phi(S'z')$ to $S(z_*)$ are less than $\epsilon_1$, and
\[
 S^{\mathsf G}_{\mathsf eF,E}\bigl(\Phi(z')\bigr)=\Phi\bigl(S'(z')\bigr) ;
\]
\item $S^{\mathsf G}_{\mathsf eF,E}\circ\Phi=\Phi\circ S'$ on a neighbourhood of $z'$.
\end{enumerate}
For an arrow, with a small open set\/ $\mathcal D'$, the same holds in the form
$S^{\mathsf G}_{\mathsf eF,E}\circ\Phi_1=\Phi_2\circ S'$.
\end{corollary}

\begin{proof}
By the proof of Lemma~\ref{lem:wo-germ}, for $w_*\in\mathsf M$ the point\/
$\mathbb H(w_*)$ is $Z_0(\mathsf u_*)$ with $\mathsf u_*=\Pi(\mathbb H(w_*))$ in a compact
subset of the set $D_e$ of Lemma~\ref{lem:sl-surface}\,(d), and
$P^\mp_0(\mathsf u_*)=f_0^{n_0^\mp}(\pi_\mp(w_*))$; so\/ $\mathsf M$ is served by\/
$\mathsf G$. Let $w$ be the point of Lemma~\ref{lem:cv-meeting} for $w'$, with a small
$\epsilon$. The points $y^\mp_*=Y^\mp_0(\mathsf u_*)$ lie in the balls $B'^\mp$ of
Lemma~\ref{lem:sl-surface}, uniformly for $w_*\in\mathsf M$, so $y^\mp\in B'^\mp$ for small
$\epsilon$; by Lemma~\ref{lem:sl-surface}\,(a), $w=Z_\flat(\mathsf u)$ with
$\mathsf u=\Pi(w)\in D_e$ close to $\mathsf u_*$, and $P^\mp_\flat(\mathsf u)=
\pi^\mp_\flat(w)$. By \eqref{eq:cv-label-transfer},
$P^-_\flat(\mathsf u)=(f^\flat)^{n_0^-}(\Phi(z'))$ and
$P^+_\flat(\mathsf u)=(f^\flat)^{n_0^+}(\Phi(S'z'))$, because $\pi'_+(w')=S'(z')$. The frozen
step is the map of the time $d$ of the frozen restricted system, so it is injective, and its
local inverses are the maps of this system in the negative time. Hence
\[
 S^{\mathsf G}_{\mathsf eF,E}\bigl(\Phi(z')\bigr)
 =(f^\flat)^{-n_0^+}\circ P^+_\flat\circ(P^-_\flat|_{D_e})^{-1}\circ(f^\flat)^{n_0^-}
 \bigl(\Phi(z')\bigr)=\Phi\bigl(S'(z')\bigr),
\]
provided that\/ $\Phi(z')$ lies in the disc $D_{\mathsf G}$ on which the left-hand side is
defined; this and the closeness of the points to $z_*$ and $S(z_*)$ follow from the
continuity of the frozen objects in all the variables, from the smallness of\/
$|\mathsf u-\mathsf u_*|$, which tends to zero with $\epsilon$ uniformly on\/ $\mathsf M$,
and from the compactness of\/ $\mathsf M$. This is (a).
The points of\/ $\mathcal U'$ near $w'$ are captured as well, with the same constant $C$:
the inequalities which define the capture are strict, the data of a meeting depend
continuously on it, and $C$ is a tracking constant of the passage. So the argument applies
to them; this gives (b). For an arrow the indices are those of the arrow and no steps occur
\textup{(}Remark~\ref{rem:wo-arrows}\textup{)}.
\end{proof}

\subsection{Records of the passages}\label{ss:cv-passages}
Let $(F,E)\in\mathbf P$, and let\/ $\mathfrak p$ be a passage, a fold passage or an arrow of
an admissible system of passages for\/ $\mathfrak r^\varrho$ on $\Lambda_{F,E}$, with its
twist chart\/ $\mathfrak T$ and its ring\/ $\fA$ \textup{(}two charts and two rings for an
arrow\textup{)}. A \emph{certified meeting} of\/ $\mathfrak p$ is a point $w$ of its lifted
meeting set whose two labels lie in the interior of the ring; for an arrow, a point of\/
$\fM$ whose labels lie in the interiors of the two rings. Its \emph{data} are the point
$x=\Xi(w)$, the points $b^-$, $b^+$ of $K(\mathfrak T,\fA)$ which correspond to its bases
at the time of $w$, and the number $\hat u=\kappa\,s(w)$ \textup{(}zero for an
arrow\textup{)}. A \emph{tracking constant} of\/ $\mathfrak p$ is an integer $C\ge1$ such
that the data of every certified meeting satisfy
\begin{equation}\label{eq:cv-C}
 \dist\bigl(x[\mp u],b^\mp[\mp u]\bigr)\le C\,e^{-\frac34\lambda u}\qquad(u\ge0),
\end{equation}
with $\lambda=\lambda(\mathfrak T)$ \textup{(}for an arrow, with the exponents of the first
chart for the past and of the second one for the future\textup{)}.

\begin{lemma}\label{lem:cv-C}
Every passage, fold passage and arrow of an admissible system has a tracking constant.
\end{lemma}

\begin{proof}
Let $w$ be a certified meeting. For a passage let $\tau_-\in(0,\tau_{\max}]$ be its number of
\ref{ps-b1}; for a fold passage the same number exists, since \ref{ps-b1} is part of
Definition~\ref{def:fx-passage}\,(b); for an arrow put $\tau_-=\tau_{\max}$: by \ref{vi-V1}
for an arrow the solution through $w$ lies at the time $-\tau_{\max}$ on a strong unstable
fibre of the first chart, with a fibre coordinate less than $r_f/C_f$. In all the cases the
labels of $w$ lie in the interior of the ring, so the base solution is defined for all times.
By \ref{T4r} with the time reversed, for $\tau\ge\tau_-$ the point of the solution through $w$
at the time $s(w)-\tau$ lies on the strong unstable fibre of the corresponding point of the
base solution, with a parameter of norm at most
$r_fe^{-\mu_f(\tau-\tau_{\max})}$. Let $T_1$ be such that $e^{-\mu_fT_1}\le\frac12$. On the
compact set of the parameters of norm at most $r_f/2$, over the compact ring, the fibre maps
are Lipschitz; hence for $u\ge u_1=\kappa(\tau_{\max}+T_1)$ the distance in
\eqref{eq:cv-C} is at most $C_1e^{-\lambda(u-u_1)}$ with a constant $C_1$ of the chart, the
map\/ $\Xi$ being Lipschitz on a compact set which contains the fibres. For $0\le u\le u_1$
it is at most the diameter of\/ $\T^n\times D$, which is finite. The future is treated in the
same way, with the second chart for an arrow, and an integer $C$ with the required property
exists.
\end{proof}

\begin{definition}[records of the passages]\label{def:cv-records}
A \emph{frame} is a tuple
\[
 (F,E,K_0,\lambda,\lambda^{(1)};\ \mathsf k,q,M,N_{\rm c},C),
\]
where $(F,E)\in\mathbf P$, $K_0$ is a compact subset of the phase space, $\lambda$,
$\lambda^{(1)}$ are real numbers, $\mathsf k$ is one of the four kinds of charts, $M$ is an
integer matrix and $q$, $N_{\rm c}$, $C$ are positive integers; the last five entries are
marks. It is the frame of a passage or a fold passage\/ $\mathfrak p$ on $\Lambda_{F,E}$ if
the twist chart\/ $\mathfrak T$ of\/ $\mathfrak p$ is of the kind\/ $\mathsf k$, has $q$
pairs and the clock data $(M,N_{\rm c})$, if $K_0=K_0(\mathfrak T,\fA)$, if $\lambda$ and
$\lambda^{(1)}$ are the exponents of\/ $\mathfrak T$
\textup{(}$\lambda^{(1)}=0$ if the chart is not on a restricted chart\textup{)}, and $C$ is a
tracking constant of\/ $\mathfrak p$. The frame of an arrow consists of the two frames of
its charts, with one $C$, and of the indices $n_-$, $n_+$ of the arrow as marks.

A \emph{record} of one of the types below consists of the frame of some\/ $\mathfrak p$ and
of the following components, taken from a configuration of\/ $\mathfrak p$ of the same
type \textup{(}Sections~\ref{ss:sl-reduction} and~\ref{ss:wo-E}\textup{)}; the type is a
mark.
\begin{enumerate}[label=\textup{(\roman*)},leftmargin=*]
\item \emph{Type M1.} The data of a certified meeting $w$ of type M1 and a line
$\ell=D\Xi(w)\ell_w$, where $\ell_w$ is a common line of the kernels $L^-_w$, $L^+_w$ of a
meeting germ of\/ $\mathfrak T$ at $w$.
\item \emph{Types J, I$_+$, I$_-$.} The data of a certified meeting at which \ref{M1} holds
and which is of the type in question.
\item \emph{Types T$_+$, T$_-$.} The data of two certified meetings $w_1\ne w_2$ with\/
$|s(w_1)-s(w_2)|<d$ which form a pair of the type in question for meeting germs with the
indices $n_1$, $n_2$ and for integers $l$, $k$; the integer $L=l+n_1-n_2$ is a mark.
\item \emph{Type E} \textup{(}for a passage or a fold passage which satisfies \ref{M1}, or
an arrow\textup{)}. A regular chart\/ $\mathcal U$ contained in a member of the cover
\textup{(}for an arrow, a small open set\/ $\mathcal D'$\textup{)}, a configuration $Z$ of
type E of its branch, representatives $x^0_i$ of the vertices and integers $a_z$, $b_z$ as
in Proposition~\ref{prop:wo-E} are given, the free vertices, the periodic vertices and the
edges being numbered by $1,\dots,v_{\mathrm{free}}$, $1,\dots,v_{\mathrm{per}}$ and
$1,\dots,e$. The components are the data of the meetings $w_z$, $z\in Z$, and the points
$\Xi(\imath(0,x^0_i))$, in this numbering; the marks are the numbers $v_{\mathrm{free}}$,
$v_{\mathrm{per}}$, $e$, the maps which assign to the number of an edge the numbers of its
tail and of its head, the integers $a_z$, $b_z$ and the minimal periods of the periodic
vertices \textup{(}for an arrow, also the ring of every vertex\textup{)}.
\item \emph{Type C.} In the same way for a configuration $(Z,x^0_1)$ of type C with the
choices of Proposition~\ref{prop:wo-C}: the components are the data of the meetings of the
edges $g_i$ and the points $\Xi(\imath(0,x^0_i))$; the marks are the number $v$, the tails
and the heads of the edges, the integers $a_i$, $b_i$, $\gamma_i$, the root of unity $\zeta$
and the multiplicity $a$.
\item \emph{Type R.} For a configuration $(\mathsf D,\mathsf U,x_0,x_0')$ of type R with an
entry $z_*$ as in \ref{wo-Ra} or \ref{wo-Rb}: the components are the points
$\Xi(\imath(0,x_0))$, $\Xi(\imath(0,x'_0))$; the sequence of the points
$\Xi(\imath(0,\mathsf D^k(x'_0)))$, $k\ge0$; for every $S$-letter of\/ $\mathsf U$ the data
of the meeting of its entry in $(\mathsf U,x_0')$; and for every $S$-letter of\/ $\mathsf D$
the data of the meeting of its entry in $(\mathsf D,x_0)$ and the sequence, indexed by
$k\ge1$, of the data of the meetings of its entries in the $k$-th copy of\/ $\mathsf D$ in\/
$\mathsf D^\infty$ read at $x_0'$, which is applied at the point $\mathsf D^{k-1}(x'_0)$
\textup{(}the numbering of Lemma~\ref{lem:wo-infinite} and
Proposition~\ref{prop:wo-R}\textup{)}. The marks are the words\/ $\mathsf D$ and\/
$\mathsf U$, the case, and the place of one use of $z_*$.
\end{enumerate}
\end{definition}

In (vi) the sequences converge: $\mathsf D^k(x_0')\to x_0$, the entries of the $k$-th copy
converge to the entries of $(\mathsf D,x_0)$ \textup{(}step (iii) of the proof of
Proposition~\ref{prop:wo-R}\textup{)}, the meeting of an entry $z\in\pi_-(\mathcal U)$ is
$(\pi_-|_{\mathcal U})^{-1}(z)$, and the data of a meeting depend continuously on it. Thus
the records of each type are of the form described in Section~\ref{ss:cv-spaces}.

\begin{proposition}[records of the passages]\label{prop:cv-passages}
\begin{enumerate}[label=\textup{(\alph*)},leftmargin=*]
\item Let $(F,E)\in\mathbf P$, and let the route\/ $\mathfrak r^\varrho$ be obstructed on
$\Lambda_{F,E}$. Then there is a record of one of the types P1, P2, P3, M1, J, I$_\pm$,
T$_\pm$, E, C, R for\/ $\mathfrak r^\varrho$ with the pair $(F,E)$.
\item For every record $v$ of one of the types M1, J, I$_\pm$, T$_\pm$, E, C, R there are
$\delta>0$ and a route chart $\hat Q_v$ for\/ $\mathfrak r^\varrho$ such that
$\pr(v')\in\cZ(\hat Q_v)$ for every record $v'$ of the same type which is $\delta$-close
to $v$.
\end{enumerate}
\end{proposition}

\begin{proof}
(a) We fix an admissible system of passages on $\Lambda_{F,E}$
\textup{(}Lemma~\ref{lem:vi-sections}\textup{)}. By Definition~\ref{def:vi-obstructed} the
level has violations for it. If\/ $\Reg$ does not satisfy the periodic exclusions, there is
a record of type P1, P2 or P3 \textup{(}Proposition~\ref{prop:cv-periodic}\,(a)\textup{)}.
Let them hold. Then, by Definition~\ref{def:nodes-system} and
Section~\ref{ss:fo-exclusions}, there is a passage of the system for which one of
\ref{M1}--\ref{M4}, \ref{K1}, \ref{K2} fails, in the local form of
Section~\ref{ss:wd-meetings}, or a fold passage for which one of these or \ref{M5} fails,
or an arrow for which \ref{K1} or \ref{K2} fails in the local sense. By
Lemma~\ref{lem:sl-reduction} a passage or a fold passage for which one of \ref{M1}--\ref{M5}
fails has a configuration of one of the types M1, J, I$_\pm$, T$_\pm$; if \ref{M1} holds
and \ref{K1} or \ref{K2} fails, then by Lemma~\ref{lem:wo-reduction}, which applies because
\ref{Pe1} holds, there are a regular chart in a member of the cover and a configuration of
type E, C or R of its branch; the same lemma gives such a configuration on a small open
set for an arrow. The meetings of a configuration are certified: they are points of\/
$\tilde\fM^\circ$, respectively of\/ $\pi_-^{-1}(\mathcal D')$. The passage has a tracking
constant by Lemma~\ref{lem:cv-C}, and the components listed in
Definition~\ref{def:cv-records} form a record.

(b) Let $v$ be a record with the pair $(F_0,E_0)$, and let\/ $\mathfrak p_0$, with\/
$\mathfrak T_0$, $\fA_0$, and the configuration be the objects from which it is taken; this
is the centre of Section~\ref{ss:cv-compare}. A record $v'$ of the same type which is
$\delta$-close to $v$ is taken from some\/ $\mathfrak p'$ on a level $\Lambda_{F,E}$, with\/
$\mathfrak T'$, $\fA'$ and a configuration; since the marks coincide and the components are
close, $(\mathfrak T',\fA')$ is $\delta$-comparable with $(\mathfrak T_0,\fA_0)$, the
tracking constant is the same, and the data of the corresponding certified meetings differ
by less than $\delta$. In each case we choose meeting germs at the centre, take the route
chart of Section~\ref{sec:sides} or~\ref{sec:words-charts}, and choose $\delta$ so small
that the meetings of $v'$ are captured by these germs; then the detection property of the
chart gives a zero of $\hat Q_v(\mathsf eF,\cdot,E)$, and $\pr(v')=(F,E)$ lies in the shadow
of $\hat Q_v$.

\emph{Type M1.} Let\/ $\mathsf G$ be a meeting germ at the meeting $w_0$ of $v$, and
$\hat Q_v$ the chart of Proposition~\ref{prop:sl-M1} for the line $\ell_0=\ell_{w_0}$
\textup{(}if $q=1$ there is no record of this type\textup{)}. By
Lemma~\ref{lem:cv-meeting} with\/ $\mathsf M=\{w_0\}$ the meeting $w'$ of $v'$ gives a
common point $w=w^-_\flat(y^-)=w^+_\flat(y^+)$ of the frozen sides with $y^\mp$ close to
$y^\mp_0$. By Proposition~\ref{prop:cv-transfer}\,(a) the line
$D\Xi^\flat(w)^{-1}D\mathcal T(x)\ell'$, where $\ell'$ is the line of $v'$, is contained in
$L^-_{\flat,w}\cap L^+_{\flat,w}$. It is close to $\ell_0$, because $\ell'$ is close to the
line of $v$, $u_x$ is small, and the maps involved depend continuously on the data. Since
$\partial_\xi w^\mp_\flat(y^\mp)$ are injective and close to
$\partial_\xi w^\mp_0(y^\mp_0)$, the affine coordinates of this line lie in the balls
$B^\mp_\eta$, and the detection property applies.

\emph{Types J and I$_\pm$.} Let\/ $\mathsf G$ be a meeting germ at the meeting $w_0$ of $v$;
its sides are transverse at $w_0$, and the labels of $w_0$ lie in the interior of the ring.
Let $\hat Q_v$ be the chart of Proposition~\ref{prop:sl-J}, respectively of
Proposition~\ref{prop:sl-I} for the same sign. For the meeting $w'$ of $v'$ let $\psi$,
$\Phi^\mp$ be as in Proposition~\ref{prop:cv-transfer}\,(b). Then
$P'^\mp=(\Phi^\mp)^{-1}\circ P^\mp_\flat\circ\psi$ near $\mathsf u'=\Pi'(w')$, and
Lemma~\ref{lem:sl-invariance} applies with $P=P^\mp_\flat$, $\phi=\psi$ and the
diffeomorphism $(\Phi^\mp)^{-1}$, for which the factor is the constant $c_\Phi^{-1}$.

That lemma is formulated for a map with its own density: for $P=P^+_\flat$ its functions
$j$, $G$, $YG$ are formed with the function $j^+_\flat$ of
Lemma~\ref{lem:sl-surface}\,(b), and for $P'^+$ with the corresponding function $j'^+$ of\/
$\mathsf G'$, while the chart of Proposition~\ref{prop:sl-I} and the configurations of
Section~\ref{ss:sl-reduction} use the density of the past label, $j_\flat$ and $j'$, also for
the sign $+$. These densities coincide near the points in question. Indeed, both labels are
transferred with the same map $\psi$ and with the same constant $c_\Phi$:
$(P^\pm_\flat\circ\psi)^*\omega=(\Phi^\pm\circ P'^\pm)^*\omega=c_\Phi\,(P'^\pm)^*\omega$, that
is,
\[
 \det D\psi\cdot\bigl(j^\pm_\flat\circ\psi\bigr)=c_\Phi\,j'^\pm\qquad\text{on }D'',
\]
with $j^-_\flat=j_\flat$ and $j'^-=j'$. At the pair $(F,E)$ of $v'$ the labels of the points
of the surface of\/ $\mathsf G'$ near $w'$ lie in the interior of the ring, so
$j'^+=j'$ on $D''$ after decreasing $D''$ \textup{(}Lemma~\ref{lem:sl-surface}\,(c) for\/
$\mathsf G'$ at the centre $(F,E)$, Lemma~\ref{lem:sl-sides}\,(b)\textup{)}. Hence
$j^+_\flat=j_\flat$ on the open set $\psi(D'')$, and there the zero curves, the fields $Y$ and
the functions $G_+$, $YG_+$ of $P^+_\flat$ formed with $j^+_\flat$ are those formed with
$j_\flat$; in the same way on $D''$ for $P'^+$, $j'^+$ and $j'$.

By (a) of Lemma~\ref{lem:sl-invariance} the density of $P'^-$ and its differential vanish at
$\mathsf u'$ if and only
if the frozen density $j_\flat$ and its differential vanish at $\psi(\mathsf u')=\Pi(w)$;
by (b), if $j'=0$, $dj'\ne0$ and $G'_\pm=Y'G'_\pm=0$ at $\mathsf u'$, then
$j_\flat=G_{\flat,\pm}=Y_\flat G_{\flat,\pm}=0$ at $\Pi(w)$, where $G_{\flat,\pm}$ is formed
with the coordinate $g$ of the chart; here $d(g\circ P^\pm_\flat)\ne0$ on the domain of the
chart. So $\Pi(w)$, which is close to $\Pi(w_0)$, is a zero of $\hat Q_v(\mathsf eF,\cdot,E)$.

\emph{Types T$_\pm$.} Let\/ $\mathfrak m_1$, $\mathfrak m_2$ be the meeting germs at the
meetings $w_{0,1}$, $w_{0,2}$ of $v$, with the indices $n_1$, $n_2$ of the label in
question and the integers $l$, $k$, and $\hat Q_v$ the chart of
Proposition~\ref{prop:sl-T}. For $v'$, with the germs of indices $n_1'$, $n_2'$ and the
integers $l'$, $k'$, we have $l'+n_1'-n_2'=L=l+n_1-n_2$. Let $\psi_i$, $\Phi_i$ be the maps
of Proposition~\ref{prop:cv-transfer}\,(b) for the two meetings and this label, so that
$P_{i,\flat}\circ\psi_i=\Phi_i\circ P'_i$ and
$\Phi_i=(f^\flat)^{n_i}\circ\Phi\circ(f')^{-n_i'}$. As for the type J, $j_{i,\flat}=0$ at
$\mathsf u_i=\psi_i(\mathsf u_i')$, the curves $\{j'_i=0\}$ are mapped by $\psi_i$ to the
curves $\{j_{i,\flat}=0\}$, and the lines spanned by $DP_i(Y_i)$, which are the images
under $DP_i$ of the tangents of these curves, correspond under $D\Phi_i$. Since\/ $\Phi$
conjugates the steps,
\[
 (f^\flat)^l\circ\Phi_1=(f^\flat)^{l+n_1}\circ\Phi\circ(f')^{-n_1'}
 =\Phi_2\circ(f')^{l+n_1-n_2+n_2'-n_1'}=\Phi_2\circ(f')^{l'}
\]
near $P_1'(\mathsf u_1')$. Hence $(f^\flat)^l(P_{1,\flat}(\mathsf u_1))=\Phi_2((f')^{l'}
(P'_1(\mathsf u'_1)))=\Phi_2(P_2'(\mathsf u_2'))=P_{2,\flat}(\mathsf u_2)$ as points of\/
$\T\times\mathsf P$, and $D(f^\flat)^l$ maps the line of the first germ to that of the
second one. In the lifted coordinates the difference
$(f^\flat)^l(P_{1,\flat}(\mathsf u_1))-P_{2,\flat}(\mathsf u_2)$ is an integer multiple of
$(1,0)$ which is close to its value $(k,0)$ at the centre, by the continuity of the frozen
objects; so it is $(k,0)$. All the components of $\hat Q_v$ vanish at
$(\mathsf u_1,\mathsf u_2)$.

\emph{Type E.} Let $\hat Q_v$ be the chart of Proposition~\ref{prop:wo-E} for the
configuration of $v$, with the germs\/ $\mathsf G_z$ at the meetings $w_z$. For $v'$ let
$x_i'$ be the representatives of the vertices, and $x_i=\Phi(x_i')$. The points
$\Xi'(\imath'(0,x_i'))$ are close to the points $\Xi_0(\imath_0(0,x_i^0))$; as in the proof
of Lemma~\ref{lem:cv-ring}\,(a), $x_i$ is close to $x^0_i$, and $x=(x_i)$ belongs to the
domain $B$. For an edge $z$, with the entry $z'=(f')^{a_z}(x'_{t(z)})$ of $v'$ and
$S'z'=(f')^{b_z}(x'_{h(z)})$, Corollary~\ref{cor:cv-branch}\,(a) for\/
$\mathsf M=\{w_z\}$ gives
\[
 S^{\mathsf G_z}_{\mathsf eF,E}\bigl((f^\flat)^{a_z}(x_{t(z)})\bigr)
 =S^{\mathsf G_z}_{\mathsf eF,E}\bigl(\Phi(z')\bigr)=\Phi(S'z')=(f^\flat)^{b_z}(x_{h(z)}),
\]
first in\/ $\T\times\mathsf P$ and then, by the closeness to the centre, in the lift in
which the edge row is computed; negative powers of the frozen step are the local inverses,
as in the proof of Corollary~\ref{cor:cv-branch}. If the vertex $i$ is periodic with the
minimal period $q_i$, then $(f^\flat)^{q_i}(x_i)=\Phi((f')^{q_i}x_i')=x_i$. By the
detection property of Proposition~\ref{prop:wo-E}, $\hat Q_v(\mathsf eF,x,E)=0$.

\emph{Type C.} Let $\hat Q_v$ be the chart of Proposition~\ref{prop:wo-C}. As for the type
E, the edge rows vanish at $x=(\Phi(x_i'))$. By Corollary~\ref{cor:cv-branch}\,(b) and the
conjugation of the steps, the frozen circuit word satisfies
$\mathsf c_{\mathsf eF,E}\circ\Phi=\Phi\circ\mathsf c'$ near $x_1'$, where\/ $\mathsf c'$ is
the circuit word of $v'$, formed with the same integers; since\/ $\mathsf c'(x_1')=x_1'$,
the matrix $D\mathsf c_{\mathsf eF,E}(x_1)$ is conjugate to $D\mathsf c'(x_1')$ by
$D\Phi(x_1')$. Hence it has the eigenvalue $\zeta$ with a kernel of the dimension $a$, and
the detection property applies.

\emph{Type R.} Let $\hat Q_v$ be the chart of Proposition~\ref{prop:wo-R}, with the germs
of its proof: the germs of step (iv) for the entries of $(\mathsf U,x_0')$ and of the
copies with the numbers $k<K_0$, the germ\/ $\mathsf G_*$, and the limit germs\/
$\mathsf G_i$ with the discs $\Delta_i$. Let\/ $\mathsf M_i$ be the set of the points of\/
$\mathcal U$ near $w_{\zeta_i}$ whose labels $\pi_-$ lie in $\Delta_i$; it is compact and
served by\/ $\mathsf G_i$, and it contains the meetings of the entries of $(\mathsf D,x_0)$
and of the copies with the numbers $k\ge K_0$ which use $\zeta_i$. Since the sequences of
$v'$ are uniformly close to those of $v$, every meeting of $v'$ is captured by the germ
which the chart assigns to the corresponding letter, for one $\delta$
\textup{(}Lemma~\ref{lem:cv-meeting} for the compact sets\/ $\mathsf M_i$ and for the
finitely many other base points\textup{)}. Let $x=\Phi(x_c')$, $x'=\Phi(x_c'')$, where
$x_c'$, $x_c''$ are the two points of the configuration of $v'$; they lie in the discs $B$,
$B'$. By Corollary~\ref{cor:cv-branch}\,(a), applied to the letters one after the other,
every frozen word of the chart, evaluated at the image under\/ $\Phi$ of a point at which
the corresponding word of $v'$ is evaluated, has as its intermediate points the images
under\/ $\Phi$ of the intermediate points of the word of $v'$; these points are close to
the positions of the centre, uniformly in the number of the copy, so they lie in the
domains of the frozen letters, and the inverse letters are the local inverses by their
uniqueness. Therefore
$\mathsf D_{\mathsf eF,E}(x)=x$, $\mathsf U_{\mathsf eF,E}(x')=x'$, and
\[
 \mathsf D^j_{\mathsf eF,E}\bigl(\mathsf E_{N,\mathsf eF,E}(x')\bigr)
 =\Phi\bigl(\mathsf D'^{\,N+j}(x_c'')\bigr)\qquad(j\ge0).
\]
The points on the right are the frozen coordinates of the points of the sequence of
positions of $v'$, which is uniformly close to that of $v$; the points
$\mathsf D^{N+j}(x_0')$ of the centre lie in the interior of $B_{r_*}$, in a compact subset
of it, because they converge to its centre $x_0$. Hence for small $\delta$ the points on
the left lie in $B_{r_*}$, and the detection property of Proposition~\ref{prop:wo-R} gives
$\hat Q_v(\mathsf eF,(x,x'),E)=0$.

\emph{Arrows.} For the types E, C, R of an arrow the proofs are the same, with the arrow
germs, the two maps\/ $\Phi_1$, $\Phi_2$ and Remark~\ref{rem:wo-arrows}: a position on the
ring with the number $i$ is transferred by the map of this ring, $x=\Phi_i(x')$, each\/
$\Phi_i$ conjugates the steps of its ring, and the branch satisfies
$S^{\mathsf G}_{\mathsf eF,E}\circ\Phi_1=\Phi_2\circ S'$
\textup{(}Corollary~\ref{cor:cv-branch}\textup{)}.
\end{proof}

\subsection{Proof of Theorem~\ref{thm:vi-main}}\label{ss:cv-proof}
For $\varrho=1,2$ let\/ $\mathcal R^\varrho$ be the set of all the records for the route\/
$\mathfrak r^\varrho$, of the types P1, P2, P3 \textup{(}Definition~\ref{def:cv-periodic}%
\textup{)} and M1, J, I$_\pm$, T$_\pm$, E, C, R
\textup{(}Definition~\ref{def:cv-records}\textup{)}, with the topology of
Section~\ref{ss:cv-spaces}: the type and the other marks are locally constant, and the
records with given marks carry the distance of their components. By
Lemma~\ref{lem:cv-separable} this space has a countable base. Let\/ $\pr_\varrho$ be the
map which sends a record to its pair $(F,E)$. By
Propositions~\ref{prop:cv-periodic}\,(b) and~\ref{prop:cv-passages}\,(b) every record $v$ has
a neighbourhood $N_v$, the set of the records of the same type which are $\delta$-close to
it, and a route chart $\hat Q_v$ for\/ $\mathfrak r^\varrho$ with
$\pr_\varrho(N_v)\subset\cZ(\hat Q_v)$. By Proposition~\ref{prop:rc-cover} there is a
countable family $(Q_j)$ of exclusion charts with
\[
 \pr_1(\mathcal R^1)\cap\pr_2(\mathcal R^2)\subset\bigcup_j\cZ(Q_j) .
\]
If $(F,E)\in\mathbf P$ and both routes are obstructed on $\Lambda_{F,E}$, then by
Proposition~\ref{prop:cv-passages}\,(a) the pair $(F,E)$ belongs to\/ $\pr_1(\mathcal R^1)$
and to\/ $\pr_2(\mathcal R^2)$. This proves Theorem~\ref{thm:vi-main}. \qed

\begin{remark}[what the proof uses]\label{rem:cv-uses}
The covering argument uses no continuity of the objects of Parts~VI and~VII with respect
to the pair $(F,E)$. A record of a nearby pair is compared with the frozen objects of the
centre through three properties of the frozen charts: they are twist charts of the nearby
level itself \textup{(}Propositions~\ref{prop:pb-twist}
and~\ref{prop:pb-nested}\textup{)}; an invariant set near the ring lies on the frozen graph
\textup{(}Lemma~\ref{lem:pb-ring}\textup{)}; and an orbit which approaches it with at least
one half of the rate of the fibres lies on a frozen fibre
\textup{(}Lemma~\ref{lem:pb-fibre}\textup{)}. The rates of the chart of the nearby pair
enter through the exponents, which are components of the records, and for the charts with
two eliminations through condition \ref{O15}.
\end{remark}
}{}

\part{Proof of the main theorems}\label{part:final}
\IfFileExists{sections/55-final.tex}{\section{Proof of the main theorems}\label{sec:final}

In this section the results of Parts~II--VIII are assembled. We prove
Theorem~\ref{thm:verification}, which was stated in Section~\ref{sec:reduction} without
proof, and deduce Theorems~\ref{thm:A}, \ref{thm:B} and~\ref{thm:C} from it and from
Theorem~\ref{thm:reduction}. We also collect in one place the conditions on the order of
the choices which were imposed in Parts~VI--VIII, and we list the results from the
literature on which the proof depends. In Part~I the integrable part is denoted by $H_0$,
and in Parts~II--VIII by $H$. Below we write $H$ where the results of Parts~II--VIII are
assembled \textup{(}Sections~\ref{ss:fin-exclusion} and~\ref{ss:fin-order}, except the
proof of Theorem~\ref{thm:verification}\textup{)}, and $H_0$ where those of Part~I are
applied \textup{(}the proof of Theorem~\ref{thm:verification}, Section~\ref{ss:fin-main}
and the remarks of Section~\ref{ss:fin-remarks}\textup{)}.

\subsection{The exclusion property}\label{ss:fin-exclusion}

\begin{proposition}\label{prop:fin-exclusion}
Let $H\in\fH$, where\/ $\fH$ is the class of Definition~\textup{\ref{def:class}}, let
$\sigma>0$, $X=\cA_\sigma$, $L=(D_1,D_2)\in\cL(H)$, and let $O'\subset\Sph(X)$ be open and
nonempty. There exist a nonempty open set $O\subset O'$, a number $\bar a>0$, a closed
interval\/ $\cI$ of positive length, for every $F\in\Sect(O,\bar a)$ a compact set
$M_F\subset\cI$ with\/ $|M_F|>\frac34|\cI|$, and a countable family $(Q_j)_{j\in\N}$ of
exclusion charts, such that
\begin{equation}\label{eq:fin-exclusion}
 (F,E)\in\cT_L(H)\ \cup\ \bigcup_{j\in\N}\cZ(Q_j)
 \qquad\text{for every }F\in\Sect(O,\bar a)\text{ and every }E\in M_F .
\end{equation}
\end{proposition}

\begin{proof}
\emph{The geometry.} By the definition of an admissible pair there are a regular value
$c_0$ of $H|_D$ and a component of the level of $c_0$ which meets $D_1$ and $D_2$. Let\/
$\cI_0$ be the interval around $c_0$ of Section~\ref{sec:energy}. By
Proposition~\ref{prop:reference} the reference energies
\textup{(}Definition~\ref{def:reference}\textup{)} form a set of full measure in\/ $\cI_0$;
we fix one of them, $E_*$.

\emph{The perturbation.} We apply Theorem~\ref{thm:prep-three} if $n=3$ and
Theorem~\ref{thm:prep-higher} if $n\ge4$, for $H$, $L$, $E_*$ and the set $O'$. The theorem
allows us to choose, one after another: the old part of the perturbation, whose direction
lies in $O'$; two routes\/ $\mathfrak r^1$, $\mathfrak r^2$ from $D_1$ to $D_2$, which lie
in the sets $U^1$, $U^2$ of Theorem~\ref{thm:routes}, with disjoint closures; the new part
of the perturbation along the routes; the corrections of the models of the nodes; and, at
the last step, a neighbourhood $O\subset O'$ of the direction of the resulting function
$B_*$, an interval\/ $\cI\ni E_*$ and a number $\bar a>0$. Every object can be taken
arbitrarily small, or large, after the preceding ones, in the sense which is made precise
in these theorems. By Proposition~\ref{prop:fin-order} below, the choices can be made so
that all the conditions \ref{O1}--\ref{O15} hold; in particular\/ $\cI$ is a closed interval
with the centre $E_*$ \textup{(}condition \ref{O11}\textup{)}. For every
$F\in\Sect(O,\bar a)$ and $E\in\cI$ the system of $H+F$ on the level $E$ has then the
normal forms of Part~V along the two routes.

The theorems of Parts~VI and~VII are stated with the conditions \ref{O1}--\ref{O11}. Below
they are applied with the numbers $\rho_1$, $C_f$, $r_f$ of the twist charts chosen as in
\ref{O12} and \ref{O13}, and to the systems of passages which are admissible in the sense
of Section~\ref{ss:vi-sections}. This is legitimate. The radius $\rho_1$ is a datum of
Theorem~\ref{thm:hyp} and of the statements which construct the twist charts
\textup{(}Proposition~\ref{prop:ring-normal}\textup{)}; these hold for every radius
$\rho_1>0$ for which the reduced chart contains the set\/
$\T\times\mathsf P_0\times\{|\zeta|<3\rho_1\}$ and its map is injective there, with
constants and thresholds which depend on the radius, and the conditions
\ref{O2}--\ref{O11} are understood with the thresholds of the radii chosen in \ref{O12}:
as is said there, the constants and the thresholds of Parts~VI and~VII which depend on the
numbers $\rho_1$ are those which correspond to the values chosen. Requirement \ref{T4r} is
preserved when $C_f$ is increased and $r_f$ is decreased \textup{(}condition
\ref{O13}\textup{)}. And a system which is admissible in the sense of
Section~\ref{ss:vi-sections} is admissible in the sense of Definition~\ref{def:nodes-system}
and of Section~\ref{ss:fo-exclusions}, with sections which have the two additional
properties \ref{vi-V0}, \ref{vi-V1}; such systems exist by Lemma~\ref{lem:vi-sections}.

\emph{The energies.} By Theorem~\ref{thm:fo-C1}, for every $F\in\Sect(O,\bar a)$ there is a
compact set $M_F\subset\cI$ with\/ $|M_F|>\frac34|\cI|$ such that on every level
$\Lambda_{F,E}$, $E\in M_F$, the two routes carry the stations of Part~VI and, at every
fold, the fold ring, the end stations and the fold passages. This is condition \ref{C1} of
Section~\ref{ss:three}. The ``choices of local constructions'' of that section are the
admissible systems of passages for a route, that is, for the part of the route between
its first and its last station, which are fixed with the route on its first and its last
segment, in $D_1$ and in $D_2$ \textup{(}Definition~\ref{def:nodes-system} and the text
after it, condition \ref{O7}, Sections~\ref{ss:fo-exclusions}
and~\ref{ss:vi-sections}\textup{)}, and the ``violations'' are the failures, for such a
system, of the exclusion hypotheses: \ref{Pe1}--\ref{Pe3} for the regular domain of the
route, \ref{M1}--\ref{M4}, \ref{K1}, \ref{K2} for the passages, \ref{K1}, \ref{K2} for the
arrows, and in addition \ref{M5} for the fold passages. Admissible systems exist
\textup{(}Theorem~\ref{thm:nodes-chains}, Lemma~\ref{lem:fo-near},
Proposition~\ref{prop:fx-passage}, Lemma~\ref{lem:vi-sections}\textup{)}.

\emph{One orbit.} Let $F\in\Sect(O,\bar a)$, $E\in M_F$, and suppose that for one of the
two routes there is an admissible system of passages for this route for which the level
$\Lambda_{F,E}$ has no violations. By Theorem~\ref{thm:fo-main}, and by
Theorem~\ref{thm:dyn-main} if the route has no fold points, there is an orbit of $H+F$ on
this level which passes from\/ $\T^n\times D_1$ to\/ $\T^n\times D_2$ inside the regular
domain of the route, which is contained in\/ $\T^n\times D$; so $(F,E)\in\cT_L(H)$. This is
condition \ref{C2}.

\emph{The charts.} By Theorem~\ref{thm:vi-main} there is a countable family $(Q_j)$ of
exclusion charts such that every pair $(F,E)$ with $F\in\Sect(O,\bar a)$, $E\in M_F$, for
which both routes are obstructed, that is, for which the level has violations for every
admissible system of each of the two routes, belongs to the shadow of some $Q_j$. This is
condition \ref{C3}. The two preceding paragraphs give \eqref{eq:fin-exclusion}; this is
Corollary~\ref{cor:vi-exclusion}.
\end{proof}

\begin{proof}[Proof of Theorem~\textup{\ref{thm:verification}}]
Let\/ $\fH$ be the class of Definition~\ref{def:class}. It is open and dense in\/ $\Xz$ by
Theorem~\ref{thm:class}. Let $H_0\in\fH$. By \ref{H1} all the critical points of $H_0$
in\/ $\overline D$ are nondegenerate and $H_0$ takes different values at different critical
points; so $H_0$ is Morse with distinct critical values on $D$
\textup{(}Definition~\ref{def:morse}\textup{)}. Let $\sigma>0$, $L\in\cL(H_0)$, and let
$O'\subset\Sph(\cA_\sigma)$ be open and nonempty. Proposition~\ref{prop:fin-exclusion}
gives the set $O$, the number $\bar a$, the charts $Q_j$ and the sets $M_F$ of
Definition~\ref{def:exclusion}; the sets $M_F$ have positive measure, hence they are
uncountable, and \eqref{eq:fin-exclusion} is \eqref{eq:exclusion}. Thus
$(H_0,\sigma,L)$ has the exclusion property. The last assertion of the theorem is
contained in Proposition~\ref{prop:fin-exclusion}.
\end{proof}

\subsection{The order of the choices}\label{ss:fin-order}
The proof depends on the order in which its objects are chosen. The table lists the
principal objects in this order. Every line is itself a sequence of choices, made in the
order in which its objects are named: an object may depend only on the objects named
before it, in its own line or in the preceding lines. The \emph{numbers} of a twist chart
\textup{(}Definition~\ref{def:ring-twist}\textup{)} are its radius, its constants and the
thresholds for the errors of the normal form from which it is obtained; the \emph{strips}
along the old saddles of the nodes and the \emph{inner stations} of a free turn are twist
charts of this kind. The width of the edge charts and the widths of the node charts are
different numbers, which are fixed at different stages; the node charts must contain the
cycles of the models up to the cuts and the strips, and their widths enter only a bound
for the amplitude. The lines 1, 6, 7, 8--9 and~10 of the table are the stages
\ref{fin-S0}--\ref{fin-S4} of the list which follows it, where the conditions
\ref{O1}--\ref{O15} which Parts~VI--VIII impose on these choices are arranged stage by
stage.
\begin{center}\small
\begin{tabular}{@{}rp{0.86\textwidth}@{}}
\hline
\phantom{0}1 & In advance: the order $k_0$ of the real norms and the orders $r$ with which
the charts of Part~III are used.\\
2 & The domain $D$ and its complex neighbourhood; the class\/ $\fH$; the integrable part
$H\in\fH$.\\
3 & The width $\sigma$ and the radius $R$.\\
4 & An admissible pair of balls $L=(D_1,D_2)$.\\
5 & The reference energy $E_*$.\\
6 & An open set of directions; the old part $V_0$ of the perturbation in it, and the old
walls. For $n\ge4$, the data of the walls: the signs, the numbers of the strips along the
old saddles, uniform for the matrices of the wall models close to the matrix of the
signs, the numbers $b_\pm$, the weight $\kappa_w$ and the tolerance $\tau$. The two
routes. For $n=3$, the numbers of the strips of the old-wall nodes. The neighbourhoods of
the folds and the twist bound $b_0$. For $n\ge4$, a preliminary node chart at every free
turn.
\end{tabular}

\begin{tabular}{@{}rp{0.86\textwidth}@{}}
7 & The design part of the perturbation along the routes. For $n=3$: the cancellation
polynomials; the width of the edge charts, the strengths being at most one; then, row by
row in the order of decreasing seniority, the strength of the row, followed by the
numbers of the strips of the nodes whose senior row it is and the numbers of the twist
charts of the edges of the row. For $n\ge4$: at every free turn, the numbers of the strip
of its model, the strength, the numbers of the inner stations, uniform for all the
admissible corrections, the distance of the inner stations from the node, the cut, the
correction, the potential of the common pairs and the numbers of the families of the
corrected model; then the radius $\rho_{\mathrm n}$ of the nodes, the radius of the node
charts of the free turns and the numbers $\varkappa_a$, $\alpha_a$; then the smooth new
part along the routes, the width of the edge charts, the numbers of the twist charts of
the edges, the distances $u_\bullet$ of the outer cuts of the free turns and the numbers
of the outer stations. In both cases, at the end: the remaining auxiliary numbers of the
normal forms \textup{(}$\rho_F$ and $M_0$ for $n=3$, $M_0$ for $n\ge4$\textup{)} and the
strips of the folds.\\
8 & For $n=3$: the cuts and the corrections of the models of the nodes. For $n\ge4$: the
accuracy, the analytic new part, the relative strength, the cuts and the corrections of
the old walls. This gives the function $B_*$.\\
9 & The numbers of the twist charts of the families of periodic orbits of the corrected
models of the nodes other than the free turns with $n\ge4$; for the folds, the inner
widths and the constants of the tuned rings; the widths of the node charts.\\
10 & The set $O$ of directions around $B_*$, the interval\/ $\cI$ of energies, the bound
$\bar a$ of the amplitude; this defines the sector.\\
11 & For every $F$ of the sector: the set $M_F$ of energies.\\
12 & The exclusion charts of the sector.\\
13 & The residual set of the families $G$, for all the admissible pairs, sectors and
charts.\\
14 & The points $p_1$, $p_2$ and the neighbourhoods $V_1$, $V_2$; the threshold $\eps_0$;
the parameter $\eps$; the energy $E$ in $M_{\eps G(\eps)}$ outside the shadows; the
admissible system of passages, the chain and the orbit.\\
\hline
\end{tabular}
\end{center}

Theorems~\ref{thm:prep-three} and~\ref{thm:prep-higher} are chains of choices
\textup{(}Figures~\ref{fig:order-three} and~\ref{fig:order-higher}\textup{)}: every
object is chosen after the preceding ones, and its parameters may be taken arbitrarily
small, or large, after them. Parts~VI, VII and~VIII use this freedom. The conditions
which they impose are stated in Sections~\ref{ss:dyn-order} \textup{(}conditions
\ref{O1}--\ref{O5}\textup{)}, \ref{ss:fo-order} \textup{(}conditions
\ref{O6}--\ref{O11}\textup{)} and~\ref{ss:vi-order} \textup{(}conditions
\ref{O12}--\ref{O15}\textup{)}. Here we arrange them according to the stage of the choice
on which they bear, together with the auxiliary numbers which Parts~VI--VIII fix between
the steps of the two theorems. The steps are those of Theorem~\ref{thm:prep-three} for
$n=3$ and of Theorem~\ref{thm:prep-higher} for $n\ge4$. Inside every stage the objects are listed in the order in which they are chosen,
and a condition which is imposed on an object involves only the objects listed before it.
\begin{enumerate}[label=\textup{(S\arabic*)},leftmargin=*,start=0]
\item\label{fin-S0} \emph{In advance.} The orders $k_{\mathrm K}$ and $k_{\mathrm F}$ of
the theorems on invariant circles of Section~\ref{sec:kam}, the order
$k_0=\max(k_{\mathrm K},k_{\mathrm F})+40$ of the real norms and the orders $r$ with which
the charts of Part~III are used: \ref{O1}, strengthened by \ref{O6}. These are fixed
integers.
\item\label{fin-S1} \emph{The old part and the routes} \textup{(}steps \ref{I3}, \ref{II3};
\ref{I4}--\ref{III4}\textup{)}. For $n\ge4$, inside the step \ref{II4}, right after the
signs $s$: a number $\tau_0>0$, which depends on $l$ and $s$ only, and the numbers of the
strips along the old saddles of the wall models, that is, the radius $\rho_1=\frac17$ of
their twist charts \textup{(}condition \ref{O12}\textup{)}, the constants $C_f$, $r_f$
\textup{(}condition \ref{O13}\textup{)}, the numbers of Propositions~\ref{prop:ring-normal}
and~\ref{prop:models-strip} and the threshold of Lemma~\ref{lem:models-tube}, all of them
uniform for the matrices $G$ of the wall model with\/ $\|G-\diag(s)\|\le\tau_0$
\textup{(}Section~\ref{ss:nodes-saddle}\textup{)}; then the numbers $b_\pm$, which are
arbitrary; the weight $\kappa_w$ \textup{(}condition \ref{O5}\textup{)}; and, after the
numbers of Theorem~\ref{thm:wall} and of Lemma~\ref{lem:ep-end-wall} for these data, the
tolerance $\tau\le\tau_0$ \textup{(}see \eqref{eq:higher-tau} and condition
\ref{O5}\textup{)}. Then the routes. After the routes, before the design part: the data of
the nodes, and for $n=3$ the numbers of the strips of the old-wall nodes and the numbers
$\eta_0$ of Theorem~\ref{thm:active} for their models, which are determined by the old part
and the routes; the points of the first and of the last station of each route
\textup{(}condition \ref{O7}\textup{)}; a finite family of clock charts which covers the
continued arcs and contains the clock charts of the node charts and of the folds
\textup{(}condition \ref{O7}, Section~\ref{ss:edges-clock}\textup{)}; for every fold the
number $u_f$ and the compact interval\/ $\cI_u$, and then the twist bound $b_0$, the minimum
of the twist, computed in the clock charts of this family, over the points of the continued
segments of the two routes outside the sets\/ $|J-J_f(E)|<\frac12u_f$ of the folds and over
$E\in\cI_u$ \textup{(}condition \ref{O7}\textup{)}; the integer $q$ and the interval\/
$\cI^\times$ of Section~\ref{ss:fe-setting}; and for $n\ge4$, at every free turn, a
preliminary node chart with its number $w_1^{(0)}$
\textup{(}Remark~\ref{rem:turn-order}\,(1)\textup{)}.
\item\label{fin-S2} \emph{The design part} \textup{(}steps \ref{III3}, \ref{IV3};
\ref{IV4}, \ref{V4}\textup{)}. For $n=3$, after the cancellation polynomials: the width
$\rho_{\mathrm e}$ of the edge charts, the constant $C_0$ and the radius $\bar\rho_F$ of
Proposition~\ref{prop:three-edges}, and the numbers $u_0$, $b_0$ of
\eqref{eq:edge-twist}, \eqref{eq:edge-divisors} near the nodes \textup{(}this $b_0$ is not
the twist bound of \ref{O7}\textup{)}; they depend only on the steps \ref{I3}--\ref{III3}
and on the order $r$, and they serve for all the strengths in $(0,1]$. Then the strengths,
which are at most one, in the order of decreasing seniority, in the step \ref{IV3}. Right
after the strength $t_\kappa$ of a row the strong systems of its edges and of the strips of
the nodes whose senior row is $\kappa$ are known, and the following numbers are fixed: for
these nodes the numbers of the strip and the number $\eta_0$; and the numbers of the
stations of this row, that is, the radius $\rho_1=\frac17$ \textup{(}condition
\ref{O12}\textup{)}, the constants $C_f$, $r_f$ \textup{(}condition \ref{O13}\textup{)}, the
accuracies $\xi_{\mathrm e}$ and $\xi_{\mathrm e}'$ of Proposition~\ref{prop:edges-chart}
and Corollary~\ref{cor:edges-passage}, the latter after the decreases of
Propositions~\ref{prop:edges-neighbours}, \ref{prop:edges-clock} and, on the senior edge of
a free turn, \ref{prop:nodes-senior}, and the radius $\rho_{\mathrm t}$ of the tubes, all of
them for the compact family of the strong systems of the arcs of this row
\textup{(}condition \ref{O2}\textup{)}. The strength of a junior row is bounded in terms of
these numbers and of the data of the senior rows
\textup{(}conditions \ref{O2}, \ref{O3}, Lemma~\ref{lem:three-strengths}\textup{)}. After
the strengths: the radius $\rho_F$ and the constant $C_F$ \textup{(}conditions \ref{O2},
\ref{O7}\textup{)}; the number $M_0$ of Proposition~\ref{prop:three-edges}
\textup{(}condition \ref{O2}\textup{)}; and the numbers of the folds, that is, the radius
$\rho_1$ of the fold charts, which is determined by the loops of the design part, the
numbers of Proposition~\ref{prop:fc-chart}, the half-width $H$ of the fold strip, the twist
bound $b_f$, the accuracy $\xi^{\mathrm f}_{\mathrm e}$ of the stations near the fold and
the thresholds of Propositions~\ref{prop:fc-ends} and~\ref{prop:fx-passage}
\textup{(}conditions \ref{O8}, \ref{O12}, Remark~\ref{rem:fc-order}\,(1)\textup{)}.

For $n\ge4$, in the step \ref{IV4}, for every free turn $a$: the numbers of the strip of
its model, which are determined by $A$, $b$, $D$, $V$ and $N$ \textup{(}conditions
\ref{O12}, \ref{O13}, Section~\ref{ss:nodes-saddle}\textup{)}; the strength $\eta_a$, below
the number $\eta_0$ and below the threshold of the strip, and so small that the cycles of
the saddle family lie in the tube of the strip \textup{(}condition \ref{O3}\textup{)}; the
class\/ $\mathcal K_a$ of the admissible corrections, the functions $\Psi$ with\/
$\|\Psi\|_{C^{k_0}}\le\eta_a$; the constant $c_0$ of Lemma~\ref{lem:turn-ends}, the width
with which this lemma is applied to the inner stations, the corresponding numbers
$M_\rho$, $C_\rho$, and the numbers of the inner stations, that is, $\rho_1=\frac17$,
$C_f$, $r_f$, the accuracies and the radius of the tubes, all of them uniform on this
class and for\/ $|v|\le w_1^{(0)}$ \textup{(}conditions \ref{O2}, \ref{O12}, \ref{O13},
Section~\ref{ss:nodes-turn}\textup{)}; the number $M_0^{\mathrm{in}}$ of the inner stations
\textup{(}condition \ref{O2}\textup{)}; the cut $e_a$ \textup{(}condition
\ref{O4}\textup{)}; the correction $\Psi_a$, admitted in Theorem~\ref{thm:active} for this
cut and belonging to the class \textup{(}condition \ref{O3}\textup{)}; the potential $U_a$;
and the numbers of the twist charts of the families of the corrected model
\textup{(}conditions \ref{O12}, \ref{O13}\textup{)}. After all the free turns: the radius
$\rho_{\mathrm n}$ \textup{(}condition \ref{O7}\textup{)}; then for every free turn the
radius of its node chart, at most $\rho_{\mathrm n}$, and its numbers $w_0$, $w$ and
$w_1\le w_1^{(0)}$ of Section~\ref{sec:freeturn}; and the numbers $\varkappa_a$, $\alpha_a$
\textup{(}conditions \ref{O3}, \ref{O13}, \ref{O15}, Remark~\ref{rem:turn-order}\textup{)}.
Then the new part, in the step \ref{V4}. After it the strong systems of all the edges and of
the folds and their loops are known, and the following are fixed: the width
$\rho_{\mathrm e}$ of the edge charts, an auxiliary number of Theorem~\ref{thm:prep-higher};
the numbers of the twist charts of the edges \textup{(}conditions \ref{O2}, \ref{O12},
\ref{O13}\textup{)}; the distances $u_\bullet$ of the outer cuts of the free turns, which
Theorem~\ref{thm:prep-higher} allows to take arbitrarily small already after the step
\ref{IV4}, and then
the numbers of the outer stations, which depend on $\varkappa_a$ \textup{(}condition
\ref{O2}, Remark~\ref{rem:turn-order}\,(3)\textup{)}; the number $M_0$ of
Theorem~\ref{thm:prep-higher} \textup{(}conditions \ref{O2}, \ref{O4}\textup{)}; and the
numbers of the folds, as for $n=3$ \textup{(}conditions \ref{O8}, \ref{O12}\textup{)}.
\item\label{fin-S3} \emph{The corrections.} For $n=3$: the cuts in the step \ref{V3}
\textup{(}condition \ref{O4}\textup{)} and the corrections in the step \ref{VI3}
\textup{(}conditions \ref{O2}, \ref{O3}, \ref{O9}\textup{)}. For $n\ge4$: the accuracy in
the step \ref{VI4} \textup{(}conditions \ref{O2}, \ref{O3}, \ref{O9}, \ref{O13}\textup{)};
the analytic new part in the step \ref{VII4}, which approximates the smooth one in the norm
of the order $k_0$ fixed in \ref{fin-S0} and is subject to no other of the conditions
\ref{O1}--\ref{O15};
the relative strength in the step \ref{VIII4} \textup{(}conditions \ref{O3}, \ref{O13},
\ref{O15}\textup{)}; the cuts of the walls in the step \ref{IX4} \textup{(}condition
\ref{O4}\textup{)}; the corrections of the walls in the step \ref{X4} \textup{(}condition
\ref{O3}\textup{)}. Of the wide error of a fold only the part which contains
$\xi_{\mathrm c}$ is bounded at this stage \textup{(}condition \ref{O9}\textup{)}. After
these steps the function $B_*$ and the corrected models of all the nodes are known, and the
following numbers are fixed: the numbers of the twist charts of the families of cycles of
the corrected models of the nodes other than the free turns with $n\ge4$
\textup{(}conditions \ref{O12}, \ref{O13}\textup{)}; the inner widths of the folds with the
constants and the thresholds of \ref{O10}, among them the number $\delta_1$ which is defined
after \eqref{eq:ft-eta}; and the widths of the node charts, which contain the cycles of the
models up to the cuts and the strips \textup{(}condition \ref{O3}; at a free turn with
$n\ge4$ this is the width of the bounded part of the active system in
Proposition~\ref{prop:turn-active}\,(a), which may also be fixed right after the correction
of the model\textup{)}. These widths enter only the thresholds $\lambda_0$ of the last step:
Propositions~\ref{prop:three-node}\,(d) and~\ref{prop:higher-walls}\,(d) hold for every
width, and at a free turn with $n\ge4$ the width enters the error \eqref{eq:turn-bounded} of
the active system only through terms which are made small in the last step.
\item\label{fin-S4} \emph{The last step} \textup{(}the step \ref{VII3}, respectively
\ref{XI4}\textup{)}, in this order. First the set $O$: the errors of the charts which
contain\/ $\|w-w_*\|$ are below the thresholds \textup{(}conditions \ref{O2}, \ref{O3},
\ref{O9}\textup{)}, and the deviation $\eta$ of the perturbation from the final
representative is below the thresholds of
Sections~\ref{sec:fold-chart}--\ref{sec:fold-section} which concern it, among them
$C_{\mathrm w}\eta\le\frac13\xi'$ for the thresholds
$\xi'$ of the wide error \textup{(}condition \ref{O9}\textup{)}, and $\eta\le\frac12\delta_1$
\textup{(}condition \ref{O11}\textup{)}. Then the interval\/ $\cI$: a closed interval with
the centre $E_*$, contained in the interiors of the intervals of the charts, of\/ $\cI_u$
and of\/ $\cI^\times$, which satisfies the conditions of Remark~\ref{rem:fc-order}\,(4), the
conditions of Proposition~\ref{prop:fx-passage} on its length, among them
$C|\cI|\le\frac1{80}r_0$, the part concerning\/ $\cI$ of the condition
$C(H+|\cI|+\xi_{\mathrm c}+d)\le\frac1{20}r_0$ of the proof of that proposition, with the
radius $r_0$ of the sections reduced as in Lemma~\ref{lem:vi-sections}, and the density
condition \eqref{eq:fe-density} \textup{(}condition \ref{O11}\textup{)}. Finally the bound
$\bar a$: the conditions on $\lambda$, $d$, $d/\vartheta$, $\Delta$ and $\delta$
\textup{(}conditions \ref{O2}, \ref{O3}, \ref{O9}, \ref{O11}\textup{)}, among them
$\bar C_h\bar d\le\frac13\xi'$ for the thresholds $\xi'$ of the wide error,
$\bar d+e^{-\mu_Lh/d}\le\frac12\delta_1$, so that $\delta\le\delta_1$, the inclusion of the
closed $3d$-neighbourhood\/ $\cI_{3d}$ of\/ $\cI$ in\/ $\cI^+\cap\cI^\times$
\textup{(}Section~\ref{sec:fold-chart}\textup{)}, \eqref{eq:fe-small}, the
bounds for $d$ of Propositions~\ref{prop:edges-neighbours} and~\ref{prop:edges-clock} for
the twist bounds $b_0$ and $b_f$, the bounds of Remark~\ref{rem:turn-order}\,(6), the
thresholds $\lambda_0$ of the widths, and the upper bounds for the cuts and for the
numbers $M_0$, $M_0^{\mathrm{in}}$ which come from the domains of the node charts, such as
$M_0\sqrt\lambda\le u_0$ and $M_0^{\mathrm{in}}\Delta\le w_1$; and the bounds of
\ref{O14}.
\end{enumerate}
Condition \ref{O15} concerns the charts with two eliminations, which occur only for
$n\ge4$. Condition \ref{O13} replaces every threshold for an error by its half, and by
the smaller thresholds which Lemma~\ref{lem:vi-sections} requires for the sections; it
bears on the same steps as the conditions which it modifies.

\begin{proposition}\label{prop:fin-order}
Let $n\ge3$, $H\in\fH$, $\sigma>0$, $L\in\cL(H)$, let $E_*$ be a reference energy for $H$
and $L$, and let $O'\subset\Sph(\cA_\sigma)$ be open and nonempty. The objects of
Theorem~\textup{\ref{thm:prep-three}}, respectively of
Theorem~\textup{\ref{thm:prep-higher}}, can be chosen so that all the conditions
\ref{O1}--\ref{O15} hold.
\end{proposition}

\begin{proof}
We choose the objects in the order of the stages \ref{fin-S0}--\ref{fin-S4}, and inside
every stage in the order of the list. Every condition of \ref{O1}--\ref{O15} bears on one
of the objects of the list, and it is of one of three kinds. The conditions of the first
kind fix integers in advance \textup{(}conditions \ref{O1}, \ref{O6}\textup{)}; they are
compatible, because \ref{O6} only increases $k_0$ and the statements of Parts~V and~VI
require lower bounds for $k_0$. The conditions of the second kind fix auxiliary numbers
which are determined by the objects already chosen and which no step of the preparation
theorems prescribes: the cover by clock charts, the neighbourhoods of the folds and the
twist bound $b_0$ \textup{(}condition \ref{O7}\textup{)}, the preliminary charts of the free
turns, the numbers of the strips, of the stations, of the inner and of the outer stations,
of the families and of the folds \textup{(}conditions \ref{O2}, \ref{O5}, \ref{O8},
\ref{O10}, \ref{O12}, \ref{O13}\textup{)}, and the widths of the charts. Each of them exists
as soon as the objects on which it depends are known, by the statement in which it is
introduced, and it is fixed at that moment. The conditions of the third kind are bounds for
a parameter of a step in terms of the objects which precede it in the list. We show that no
condition involves an object which is chosen later, so that the order has no cycles, and
that the bounds of the third kind are compatible.

\emph{No condition involves a later object.} For every condition the objects on which it
depends are named in its statement, and they precede in the list the object on which it
bears. We recall the cases in which this is not evident; the order of the list has been
arranged for them.

\textup{(a)} \emph{The twist bounds.} The twist bound $b_0$ is defined in \ref{O7}
through the unperturbed system outside the neighbourhoods of the folds, in the finitely
many clock charts of the cover, so it is known before the strengths, on which the
conditions of \ref{O2} are imposed. Near a fold the stations use the bound $b_f$ and their
own accuracy, which are fixed in \ref{O8} after the design part; the corresponding errors
are made small by \ref{O9} and by the last step, and they do not require the strengths to
be small.

\textup{(b)} \emph{The strengths for $n=3$.} The strong system of an edge of the row
$\kappa$ is the pendulum with the potential \eqref{eq:three-Vs} and the strong matrix
$\mathsf K=\cQ_{p_b}(\kappa,\kappa)/\nu(p_b)$, and its loops lie in the set
\[
 |P|\le2\,\Bigl(\frac{t_\kappa\,|P_\kappa(p_b)|}{|\cQ_{p_b}(\kappa,\kappa)|}\Bigr)^{1/2} .
\]
For $t_\kappa\le1$ the right-hand side is bounded, uniformly on the arcs and for the
energies close to $E_*$, by a number which is known after the step \ref{III3}; so the width
$\rho_{\mathrm e}$ is fixed before the strengths
\textup{(}Section~\ref{ss:three-edges}\textup{)}. The constants of
Proposition~\ref{prop:three-edges} depend on the strengths only through the bound
$t_\kappa\le1$. The numbers of the stations of a row depend on its strength, on the
polynomial $P_\kappa$, on $\rho_{\mathrm e}$, on the twist bound $b_0$, on the cover by
clock charts and, on the senior edge of a free turn, on the strip of the turn, and they are
fixed right after this strength. Each statement of Part~VI in which they are used concerns
the stations of one row: those of Section~\ref{sec:dyn-edges} concern one arc, the junction
at a cut uses the junior row of the node, Proposition~\ref{prop:nodes-senior} the senior
row, and the stations near a fold the row of the fold. Hence the bounds for the strength of
a junior row, among them the bound for the error $C_0t_{l_a}$ on the senior side of a free
turn \textup{(}Proposition~\ref{prop:three-edges}\,(c)\textup{)} by the accuracy of the
senior row, involve only the steps \ref{I3}--\ref{III3}, $\rho_{\mathrm e}$, $C_0$, the
strengths of the senior rows and the numbers fixed after them; and the strengths are chosen
in the order of decreasing seniority. The requirement of \ref{O12} does not involve the
strength: the section of a passage is placed at the point of the loop at which the strong
angle differs by one half from its value at the saddle; this point has the distance at least
one half from the translates of the saddle, and $\rho_1=\frac17$ satisfies $2\rho_1<\frac12$
and the embedding condition $6\rho_1<1$. The same holds for the strips of the nodes.

\textup{(c)} \emph{The strips for $n\ge4$.} The strong system of the strip of an old wall
is
\[
 N(\zeta)=\tfrac12\,\mathsf p_\perp\cdot G_{\perp\perp}\mathsf p_\perp
 +\sum_{j\ge2}\bigl(\cos(2\pi z_j)-s_j\bigr) ;
\]
it does not involve $b_\pm$, $\kappa_w$ and $\tau$, except through the matrix $G$, for
which\/ $\|G-\diag(s)\|\le\tau_0$. Its loops persist on this compact set of matrices
\textup{(}Lemma~\ref{lem:loop-persist}\textup{)}, the deviation of its linear part at the
saddle from that for $G=\diag(s)$ is within the allowance of Theorem~\ref{thm:hyp} if
$\tau_0$ is small, and the numbers of the strip are uniform on this set by the continuity
of the loops and the parametric form of Lemma~\ref{lem:vi-box}. So they are fixed before
$\kappa_w$ and $\tau$, which they bound \textup{(}condition \ref{O5}\textup{)}. The strip of
a free turn depends only on $A$, $b$, $D$, $V$ and $N$, and it is fixed before $\eta_a$,
which it bounds \textup{(}condition \ref{O3}\textup{)}. In both cases every loop joins the
saddle to a translate along one angle, and the section is placed where this angle differs by
one half from its value at the saddle; so $\rho_1=\frac17$ is admissible, as in
\textup{(b)}.

\textup{(d)} \emph{The inner stations of a free turn for $n\ge4$.} Their strong potentials
are $\mathsf m_cW_e$ and $\mathsf m_cW_{e'}$
\textup{(}Section~\ref{ss:nodes-turn}\textup{)}; they contain the parts $\Psi_a^{(1)}$,
$\Psi_a^{(2)}$ of the correction which occur in \eqref{eq:higher-turn-ends}, and the
correction is chosen after $M_0^{\mathrm{in}}$ and the cut, which the thresholds of these
stations bound. Therefore the numbers of the inner stations are taken uniform on the
class\/ $\mathcal K_a$. This is possible \textup{(}see Section~\ref{ss:nodes-turn} for
the details\textup{)}. The Fourier coefficients of a function of
the class satisfy\/ $|c_k|\le\eta_a(2\pi|k|_\infty)^{-k_0}$; since
$k_0\ge k_{\mathrm K}+40$, its parts $\Psi^{(1)}$, $\Psi^{(2)}$ differ from constants by at
most $10^{-17}\eta_a$ in the norm of $C^{k_{\mathrm K}+18}$, in which the strong potentials
of the inner stations enter Proposition~\ref{prop:edge-graph}. Hence for every member of the
class, and for every limit of members, the two functions \eqref{eq:higher-turn-ends} have
unique points of maximum, which are nondegenerate. By the theorem of Arzel\`a and Ascoli the
class is relatively compact in $C^{k_{\mathrm K}+18}$. Thus the strong systems of the inner
stations form a compact family over the closure of the class, the points\/
$|v|\le w_1^{(0)}$ and the energies close to $E_*$, with uniformly nondegenerate saddles
and with loops which depend continuously on the parameters. The numbers of
Propositions~\ref{prop:edge-graph} and~\ref{prop:ring-normal} are locally uniform, and
those of Corollary~\ref{cor:edges-passage} are uniform on compact families with continuous
loops; a finite cover gives numbers which depend only on $\eta_a$ and on the data of the
turn. The requirement of \ref{O12} holds with $\rho_1=\frac17$ for every member of the
class, as in \textup{(b)}: an inner station has one strong pair, whose loops join the
saddle to its translates by $\pm1$.

\textup{(e)} \emph{The chart of a free turn for $n\ge4$.} The constant $c_0$ of
Lemma~\ref{lem:turn-ends} comes from a bound\/ $|\mathsf h_c'(v)|\ge c\,|v|$ with a number
$c$ which depends only on the matrices\/ $\mathsf D_c$, so it does not depend on $w_1$;
and $M_\rho$, $C_\rho$ depend only on $c_0$, $\rho$ and a bound for the norm of the
potential. The functions $\mathsf h$, $\chi$, $\mathsf h_c$, $\mathsf D_c$, $\mathsf m_c$
are determined by the integrable part in the node chart, and a decrease of the radius of
the chart only restricts their domains. So the inner constants, taken uniform for\/
$|v|\le w_1^{(0)}$, remain valid when the radius of the chart is taken at most
$\rho_{\mathrm n}$ and $w_0$, $w$, $w_1$ at most $w_1^{(0)}$; and no object which is chosen
before $\rho_{\mathrm n}$ depends on $w_0$, $w$, $w_1$. The radius $\rho_{\mathrm n}$
itself follows the correction, because the divisors of the node charts involve the wave
vectors of the function $W_a$ \textup{(}step \ref{IV4}\,(iii)\textup{)}.

\textup{(f)} \emph{The models of the nodes and the cuts.} The thresholds for the
corrections of the models are those of Theorems~\ref{thm:active} and~\ref{thm:wall},
which depend on the models before the correction. The thresholds which depend on the
corrected model of a free turn with $n\ge4$ bound $\varkappa_a$, $\alpha_a$, $\xi$ and the
last step, which are chosen after it; those which depend on the corrected models of the
other nodes bound the last step. In \ref{O15} the bound for $\varkappa_a$ depends on the
model of the free turn and on the potential of the common pairs, which precede
$\varkappa_a$ in the step \ref{IV4}, and the bound for the relative strength depends on
the data of the old walls of the steps \ref{I4}--\ref{III4}. The lower bounds for the cuts
\textup{(}condition \ref{O4}: the conditions \eqref{eq:three-cut-far},
\eqref{eq:higher-cut-far}, the condition \eqref{eq:nodes-cut}, which also controls the shift
of the momenta of the edge chart at the cut, and their analogues at the free turns\textup{)}
involve the numbers $e_0$ of the model theorems, the numbers $M_0$, $M_0^{\mathrm{in}}$, the
radii of the tubes of the stations, the strengths and the constants of the edge charts, and
at the free turns with $n\ge4$ the constant $c_0$ and the class of the corrections; all of
them precede the cuts. The widths of the node charts are fixed after the corrected models,
whose cycles up to the cuts they contain, and they enter only the thresholds $\lambda_0$ of
the last step.

\textup{(g)} \emph{The folds.} The section of a fold passage is placed at a point of a
loop of the design part, and \ref{O12} fixes the radius $\rho_1$ of the fold chart by
this point; the loops of the fold chart differ from those of the design part by
$O(\xi_{\mathrm c}+d)$, and the conditions involved are open, so they persist under the
later upper bounds for $\xi_{\mathrm c}$ and $d$. The conditions of \ref{O8} on $H$ involve
the design data, the loops and the radius $r_0$ of the sections, which is reduced as in
Lemma~\ref{lem:vi-sections} before $H$ is chosen; the length of\/ $\cI$ enters
Proposition~\ref{prop:fx-passage} only in the last step. Of the wide error the part which
contains $\xi_{\mathrm c}$ is bounded at the stage of the corrections
\textup{(}condition \ref{O9}\textup{)}, the part which contains $\eta$ by the sector, and
the part which contains $\bar d$ by the amplitude; the number $\delta_1$ is known after the
inner widths, before the sector.

\emph{The bounds are compatible.} The conditions which contain the amplitude, that is,
$\lambda$, $d$, $\delta$ or $\Delta$, are conditions on the last step. Each of them says
that a quantity which tends to zero with the amplitude, multiplied by numbers which are
fixed before, is small; so they hold for all sufficiently small amplitudes once the other
objects are fixed, and they do not restrict the earlier choices. This applies also to
those of them which, read as bounds for an earlier parameter, go in the direction
opposite to the other bounds for it: the upper bounds for the cuts, for the numbers
$M_0$, $M_0^{\mathrm{in}}$ and for the widths, which say that the cycles of the cut levels
and the points at the distances $M_0$, $M_0^{\mathrm{in}}$ from the nodes, in the units
$d$, $\delta$, $\Delta$ of the action, lie in the domains of the node charts, and that
$\lambda$ is below the thresholds $\lambda_0$ of the widths; and the lower bounds such as
$d\le b_0u_\bullet$ of Remark~\ref{rem:turn-order}\,(6), $30d\le H$, $d\le h/(R+4)$ and the
smallness of $d/\vartheta$ and of $d/(\vartheta\varkappa_a)$. Apart from these, all the
bounds for one parameter have the same direction: lower bounds for the cuts, for the
numbers $M_0$, $M_0^{\mathrm{in}}$, for the widths and for the spectra of the corrections,
and upper bounds for all the other parameters. There is no hidden lower bound: the
thresholds which tend to zero together
with a parameter, such as those of the stations of a row when its strength tends to zero,
those of the outer stations when $\varkappa_a$ tends to zero, or $b_f$ when $H$ tends to
zero, bound only objects which are chosen later. Every parameter is subject to finitely
many bounds, because there are finitely many rows, nodes, edges, folds and charts of every
kind, the stations being described by finitely many compact families; and the preparation
theorems allow every parameter to be taken arbitrarily small, respectively large, after
the preceding objects. Hence the bounds can be satisfied one object after another.

Finally, no condition contains a lower bound for the amplitude: the conditions on the last
step are upper bounds for the size of the set $O$, for the length of\/ $\cI$ and for
$\bar a$, the bound for $\bar a$ being imposed after\/ $\cI$. An interval\/ $\cI$ with the
density condition \eqref{eq:fe-density} of \ref{O11} exists: the reference energy $E_*$ is
a point of density of the sets in question \textup{(}Proposition~\ref{prop:reference}\,(d)
and the proof of Theorem~\ref{thm:fe-energy}\textup{)}, so the condition holds for every
sufficiently short closed interval with the centre $E_*$.
\end{proof}

The proposition is a statement about the lists of Sections~\ref{ss:dyn-order},
\ref{ss:fo-order} and~\ref{ss:vi-order}; the verification that each individual condition
has the form described is made where the condition is stated.

\subsection{Proof of Theorems A, B and C}\label{ss:fin-main}
Let\/ $\fH$ be the class of Definition~\ref{def:class}; it does not depend on $\sigma$ and
$R$. By Theorem~\ref{thm:verification}, which is now proved, it is open and dense in\/
$\Xz$, and for every $H_0\in\fH$ and every $\sigma>0$ the function $H_0$ is Morse with
distinct critical values on $D$ and $(H_0,\sigma,L)$ has the exclusion property for every
$L\in\cL(H_0)$. These are the hypotheses of Theorem~\ref{thm:reduction}.

\begin{proof}[Proof of Theorem~\textup{\ref{thm:A}}]
Let $H_0\in\fH$ and $\sigma,R>0$. By Theorem~\ref{thm:reduction}\,(a) there is a dense
$G_\delta$ subset\/ $\cG$ of\/ $\fF_{\sigma,R}$ with the properties \textup{(i)} and
\textup{(ii)}.
\end{proof}

\begin{proof}[Proof of Theorem~\textup{\ref{thm:B}}]
Let $H_0\in\fH$ and $\sigma>0$. By Theorem~\ref{thm:reduction}\,(b) there is a dense
$G_\delta$ subset\/ $\cS$ of\/ $\Sph(\cA_\sigma)$ such that $(H_0,u)$ has the diffusion
property for every $u\in\cS$.
\end{proof}

\begin{proof}[Proof of Theorem~\textup{\ref{thm:C}}]
Let $\sigma,R>0$ and let\/ $\cY$ be one of the three spaces of the theorem. Every
$H_0\in\fH$ satisfies the hypotheses of Theorem~\ref{thm:reduction} for this $\sigma$, and\/
$\fH$ is open and dense in\/ $\Xz$. By Theorem~\ref{thm:reduction}\,(c) the set of the pairs
$(H_0,G)\in\Xz\times\cY$ which have the diffusion property is residual in\/
$\Xz\times\cY$.
\end{proof}

\subsection{The structure of the proof}\label{ss:fin-structure}
For the convenience of the reader we list the statements through which the three
conditions of Section~\ref{ss:three} are obtained.

\emph{Condition \ref{C1}.} The class\/ $\fH$ \textup{(}Theorem~\ref{thm:class}\textup{)},
the reference energies \textup{(}Proposition~\ref{prop:reference}\textup{)} and the two
routes \textup{(}Theorem~\ref{thm:routes}\textup{)} are constructed in Part~II. The
perturbation is chosen in Part~V \textup{(}Theorems~\ref{thm:prep-three}
and~\ref{thm:prep-higher}\textup{)}; the normal forms along the routes are those of
Part~III, which rest on the elimination of hyperbolic pairs
\textup{(}Theorem~\ref{thm:hyp}\textup{)}, and the models of the nodes are those of
Part~IV \textup{(}Theorems~\ref{thm:active} and~\ref{thm:wall}\textup{)}. The stations of
the edges are obtained in Part~VI from the theorem on invariant circles
\textup{(}Theorem~\ref{thm:ring-kam}, proved in Section~\ref{sec:kam}\textup{)}. The folds
are prepared in Part~VII: the tuned circle and the tuned ring
\textup{(}Theorems~\ref{thm:ft-circle} and~\ref{thm:ft-ring}\textup{)} and the common
energy \textup{(}Theorem~\ref{thm:fe-energy}\textup{)} give Theorem~\ref{thm:fo-C1}.

\emph{Condition \ref{C2}.} A chain of anchors gives an orbit
\textup{(}Theorems~\ref{thm:dyn-orbit} and~\ref{thm:ch-orbit}\textup{)}. Under the
exclusion hypotheses there are chains along the edges
\textup{(}Theorem~\ref{thm:edges-chain}\textup{)} and through the nodes
\textup{(}Theorem~\ref{thm:nodes-chains}\textup{)}; this is Part~VI. The passage of a fold
\textup{(}Theorems~\ref{thm:fo-transfer} and~\ref{thm:fp-transfer}\textup{)} rests on the
barrier \textup{(}Theorem~\ref{thm:br-barrier}\textup{)} and on the rigidity of two exact
tori \textup{(}Theorem~\ref{thm:tt-rigidity}\textup{)}. Together they give
Theorem~\ref{thm:fo-main}.

\emph{Condition \ref{C3}.} The route charts and the covering principle
\textup{(}Propositions~\ref{prop:rc-joint} and~\ref{prop:rc-cover}\textup{)}, the frozen
charts and the probes \textup{(}Propositions~\ref{prop:pb-twist}, \ref{prop:pb-nested},
Lemma~\ref{lem:pb-box}\textup{)}, the charts for the configurations of all the types with
the reductions of the exclusion hypotheses to the absence of configurations
\textup{(}Sections~\ref{sec:periodic}--\ref{sec:words-charts}\textup{)}, and the records
\textup{(}Propositions~\ref{prop:cv-periodic} and~\ref{prop:cv-passages}\textup{)} give
Theorem~\ref{thm:vi-main}; this is Part~VIII.

\emph{The reduction.} Theorem~\ref{thm:reduction} is proved in
Section~\ref{sec:proof-reduction}; it uses the theorem of Sard, whose case of maps of
class $C^1$ between spaces of equal dimension is proved in Appendix~\ref{app:sard}, the
lemma of Morse, and the theorems of Baire and of Kuratowski and Ulam \textup{(}items
\textup{(1)}, \textup{(2)} and~\textup{(8)} below\textup{)}.

\emph{Results from the literature.} The following results are used without proof.
\begin{enumerate}[label=\textup{(\arabic*)},leftmargin=*]
\item The theorem of Sard \cite{Sard42}, in Sections~\ref{sec:proof-reduction},
\ref{sec:class}--\ref{sec:routes}, \ref{sec:prep} and~\ref{sec:barrier}, directly or
through Appendix~\ref{app:semialg}; its case of maps of class $C^1$ between spaces of equal
dimension is proved in Appendix~\ref{app:sard}. The basic facts on semialgebraic sets
\cite{BCR98} and the existence of Whitney stratifications of semialgebraic sets
\cite{NTT14}, in the construction of the class\/ $\fH$ \textup{(}Section~\ref{sec:class}
and Appendix~\ref{app:semialg}\textup{)}.
\item The theorem of Baire \cite[Theorem~8.4]{Kechris95}, in Sections~\ref{sec:setting},
\ref{sec:proof-reduction}, \ref{sec:routes} and~\ref{sec:words}, and the theorem of
Kuratowski and Ulam \cite[Theorem~8.41]{Kechris95}, in the proof of
Theorem~\ref{thm:reduction}\,(c), which gives Theorem~\ref{thm:C}.
\item The theorem of Birkhoff on the invariant sets of twist maps of the annulus
\cite[Chapter~I]{Herman83}, \cite[p.~41]{Fathi83}, in the form of
\cite[Theorem~5]{Labrousse12} \textup{(}Theorem~\ref{thm:br-birkhoff}\textup{)}, in the
construction of the barrier.
\item The theorem of Dimitroglou Rizell, Goodman and Ivrii on exact Lagrangian tori in the
cotangent bundle of the two-dimensional torus \cite[Theorem~B]{DGI16}
\textup{(}Theorem~\ref{thm:tt-dgi}\textup{)}.
\item In Section~\ref{sec:fold-passage}: the theorem of Jordan \cite{Hatcher02}, the
theorem of Riemann on conformal maps and the theorems of Carath\'eodory and of Kellogg and
Warschawski \cite{Pommerenke92}, which give the smooth theorem of Schoenflies
\textup{(}Lemma~\ref{lem:fp-disc}\textup{)}, and the extension lemma for smooth functions
on closed submanifolds \cite{Lee13}; in Sections~\ref{sec:two-tori}
and~\ref{sec:fold-passage}, the extension theorem of Seeley \cite{Seeley64}.
\item The stable manifold theorem for hyperbolic fixed points of diffeomorphisms and for
hyperbolic equilibria and periodic orbits of vector fields, together with the continuous
dependence of the local stable and unstable manifolds on the system in the topology of
$C^1$ \cite{PdM82,KH95}, \cite[Theorem~5.1]{HPS77}, in Parts~IV--VIII, in particular in
Sections~\ref{sec:wall-regular} \textup{(}Lemma~\ref{lem:loop-persist}\textup{)},
\ref{sec:chains} and~\ref{sec:passage}; the theorem of
Poincar\'e on the homeomorphisms of the circle \cite{KH95} and the normal form of the
elements of a free product of groups \cite{LS77}, in Section~\ref{sec:words}.
\item The theorems of Jackson and of Bernstein on the approximation by trigonometric
polynomials \cite{DeVoreLorentz}, in Section~\ref{sec:kam}.
\item Standard facts of the theory of ordinary differential equations
\cite{Hartman02,Lang99}; of analysis \cite{Rudin76,Lang99}, among them the implicit
function theorem in Banach spaces and the preparation theorem of Weierstrass; of topology,
differential topology and Riemannian geometry
\cite{Milnor63,Milnor65,NomizuOzeki61,Lee13,Hatcher02}, among them the lemma of Morse and
the invariance of domain; and of measure theory, among them the recurrence theorem of
Poincar\'e and the weak$^*$ compactness of the set of the probability measures on a
compact space \cite{Walters82}. They are quoted at the places where they are used.
\end{enumerate}
No theorem on the persistence of invariant circles or tori is taken from the literature:
the invariant circles which are used are obtained in Section~\ref{sec:kam}. Apart from the
theorem of Birkhoff \textup{(}item~\textup{(3)}\textup{)} and the theorem of Poincar\'e on
the homeomorphisms of the circle \textup{(}item~\textup{(6)}\textup{)}, the facts of the
theory of twist maps of the annulus which are used are proved in Section~\ref{sec:twist}.
The normally hyperbolic invariant manifolds, that is, the invariant graphs and their
fibres, are obtained in Sections~\ref{sec:nhim} and~\ref{sec:smallstep}, in the form in
which they are used, with constants which do not depend on the velocity of the free motion
and on the period; from the theory of hyperbolic invariant sets only the local facts of
item~\textup{(6)} are taken from the literature.

\subsection{Remarks}\label{ss:fin-remarks}
\begin{remark}[what the proof gives]\label{rem:fin-gives}
Let $H_0\in\fH$, let $G$ belong to the residual set of Theorem~\ref{thm:A}, and let
$p_1,p_2$, $V_1,V_2$ be as in Definition~\ref{def:DP}. In the proof of
Theorem~\ref{thm:reduction}\,(a) \textup{(}Section~\ref{ss:targets}\textup{)} open
neighbourhoods $\beta_1$, $\beta_2\subset D$ of $p_1$, $p_2$ with
$\T^n\times\beta_i\subset V_i$ are chosen. If they meet, a short solution through a point
of\/ $\T^n\times(\beta_1\cap\beta_2)$ suffices, and no route is used. Otherwise the orbit
which the proof provides for a small $\eps\ne0$ lies on an energy level of $H_\eps$ whose
energy belongs to the set $M_F$ of Theorem~\ref{thm:fo-C1} for $F=\eps G(\eps)$, and it
stays in the regular domain of one of the two routes which were fixed, together with a
sector, for an admissible pair of rational balls in $\beta_1$ and $\beta_2$
\textup{(}Lemma~\ref{lem:targets}\textup{)} and for the sign of $\eps$. The two routes lie
over disjoint sets of actions; which of them carries the orbit, and the energy of the
orbit, may change with $\eps$.
\end{remark}

\begin{remark}[what the proof does not give]\label{rem:fin-not}
The proof contains no estimate of the time $T$ in Definition~\ref{def:DP} and no estimate
of the threshold $\eps_0$. The energy of the orbit is not prescribed. The orbit visits two
neighbourhoods; orbits which visit a prescribed finite or infinite sequence of
neighbourhoods are not considered. The exceptional sets are of the first category in
fixed Banach spaces of analytic functions; nothing is asserted about their measure in
finite-dimensional families of perturbations, or about spaces of germs with variable
domains. To our knowledge these questions remain open for generic analytic data, which
is the setting of this paper, and so does the case of unbounded domains of actions.
\end{remark}

\begin{remark}[the hypotheses]\label{rem:fin-hyp}
The number of degrees of freedom is at least three throughout. For $n=2$ the
two-dimensional invariant tori of the theory of Kolmogorov, Arnold and Moser
\cite{Kolmogorov54,Arnold63,Moser62} divide the three-dimensional energy levels, and
orbits of the kind considered here do not exist in general.
The conditions \ref{H1}--\ref{H4} which define\/ $\fH$ concern the jets of the integrable
part of a bounded order at the points of\/ $\overline D$ and, in \ref{H1}, its values at
the pairs of critical points; no convexity is assumed, and
the folds of the edges, which are treated in Part~VII, are present in general.
\end{remark}
}{}

\clearpage
\appendix
\section{Sard's theorem in equal dimensions}\label{app:sard}

The proof of Proposition~\ref{prop:nondegenerate} uses Sard's theorem for maps of class $C^1$
between manifolds of the same dimension. In this case no further smoothness is needed
\cite{Sard42}. For the reader's convenience we give the short proof.

\begin{lemma}\label{lem:sard}
Let $M$ be a second countable manifold of class $C^1$ and of dimension $d\ge1$, and let
$f:M\to\R^d$ be a map of class $C^1$. Then the set of critical values of $f$ has Lebesgue
measure zero.
\end{lemma}

\begin{proof}
A point of $M$ is critical if the rank of $df$ at this point is less than $d$. Since $M$ is
covered by countably many charts and every open subset of $\R^d$ is a countable union of closed
cubes, it suffices to prove the following. Let $f$ be a $C^1$ map from a neighbourhood of a
closed cube $K\subset\R^d$ of side $a$ to $\R^d$; then the image of the set of critical points of
$f$ lying in $K$ has measure zero.

Let $\mu=\sup_K\|Df\|$ and let
\[
 \omega(\delta)=\sup\{\|Df(x)-Df(x')\|:\ x,x'\in K,\ |x-x'|\le\delta\},
\]
so that $\omega(\delta)\to0$ as $\delta\to0$. Divide $K$ into $N^d$ closed cubes of side $a/N$
and diameter $\delta_N=\sqrt d\,a/N$. Let $K'$ be one of them and suppose that it contains a
critical point $x_0$. For $x\in K'$,
\[
 f(x)-f(x_0)-Df(x_0)(x-x_0)=\int_0^1\bigl(Df(x_0+t(x-x_0))-Df(x_0)\bigr)(x-x_0)\,dt ,
\]
so that $|f(x)-f(x_0)-Df(x_0)(x-x_0)|\le\omega(\delta_N)\,\delta_N$. The image of $Df(x_0)$ is
contained in a hyperplane $\Pi\subset\R^d$, and $|Df(x_0)(x-x_0)|\le\mu\,\delta_N$. Therefore
$f(K')$ lies in the set of points whose distance from the disc
$\{f(x_0)+v:\ v\in\Pi,\ |v|\le\mu\,\delta_N\}$ is at most $\omega(\delta_N)\delta_N$. This set
is contained in a rectangular box with $d-1$ sides of length
$2(\mu+\omega(\delta_N))\delta_N$ and one side of length $2\,\omega(\delta_N)\delta_N$, so
\[
 \operatorname{vol}f(K')\le2^d\bigl(\mu+\omega(\delta_N)\bigr)^{d-1}\omega(\delta_N)\,\delta_N^{\,d}.
\]
There are at most $N^d$ such cubes, and $N^d\delta_N^{\,d}=(\sqrt d\,a)^d$. Hence the image of
the critical points in $K$ is covered by sets of total volume at most
$2^d(\sqrt d\,a)^d\bigl(\mu+\omega(\delta_N)\bigr)^{d-1}\omega(\delta_N)$, which tends to zero as
$N\to\infty$.
\end{proof}

\section{Transversality and semialgebraic sets}\label{app:semialg}

This appendix collects the facts of general nature used in Part~II.

\subsection{Sard's theorem and parametric transversality}

\begin{theorem}[Sard \cite{Sard42}]\label{thm:sard-general}
Let $M$ be a second countable manifold of class $C^r$ and of dimension $a$, and let
$f:M\to\R^b$ be a map of class $C^r$, where $r\ge\max(a-b+1,1)$. Then the set of critical
values of $f$ has Lebesgue measure zero.
\end{theorem}

If $a<b$, every point of $M$ is critical, and the theorem says that $f(M)$ has measure zero;
in this case it follows from Lemma~\ref{lem:sard}, applied to the map $(x,x')\mapsto f(x)$ of
$M\times\R^{b-a}$ to $\R^b$, all of whose points are critical.

Let $f:W\to Y$ be a $C^1$ map of manifolds and $Z\subset Y$ a $C^1$ submanifold. The map $f$
is \emph{transversal to $Z$ at $p\in W$} if either $f(p)\notin Z$ or
\[
 Df(p)\,T_pW+T_{f(p)}Z=T_{f(p)}Y .
\]

\begin{lemma}[parametric transversality]\label{lem:param-transversal}
Let $W$ be a second countable smooth manifold of dimension $a$, let $\mathsf P$ be an open
subset of a finite-dimensional real vector space, let $Y$ be a smooth manifold and let
$F:W\times\mathsf P\to Y$ be a smooth submersion. Let $Z\subset Y$ be a submanifold of class
$C^r$ and of codimension $c$, where $r\ge\max(a-c+1,1)$. Then for almost every
$P\in\mathsf P$ the map $F_P=F(\cdot,P):W\to Y$ is transversal to $Z$ at every point of $W$.
In particular, if $c>a$, then $F_P(W)\cap Z=\varnothing$ for almost every $P$.
\end{lemma}

\begin{proof}
Since $F$ is a submersion, $\widetilde Z=F^{-1}(Z)$ is a submanifold of $W\times\mathsf P$ of
class $C^r$ and of codimension $c$, with
$T\widetilde Z=(DF)^{-1}(TZ)$. Let $\pi:\widetilde Z\to\mathsf P$ be the restriction of the
projection. It is a map of class $C^r$ between manifolds of dimensions $a+\dim\mathsf P-c$ and
$\dim\mathsf P$, so by Theorem~\ref{thm:sard-general} almost every $P$ is a regular value of
$\pi$. Let $P$ be a regular value, let $(p,P)\in\widetilde Z$ and $y=F(p,P)$, and let
$\zeta\in T_yY$. There is $(x,\Pi)\in T_pW\times T_P\mathsf P$ with $DF(p,P)[x,\Pi]=\zeta$.
Since $P$ is a regular value of $\pi$, there is $x'$ with $(x',\Pi)\in T_{(p,P)}\widetilde Z$,
so that $DF(p,P)[x',\Pi]\in T_yZ$. Then
\[
 \zeta=DF_P(p)[x-x']+DF(p,P)[x',\Pi]\in DF_P(p)\,T_pW+T_yZ .
\]
If $c>a$, then $\dim\widetilde Z<\dim\mathsf P$, the regular values of $\pi$ are the points
outside $\pi(\widetilde Z)$, and for such $P$ the image $F_P(W)$ does not meet $Z$.
\end{proof}

The lemma will also be applied to countably many submanifolds $Z$ at once and, with $a=0$, to
maps of a point.

\begin{lemma}[openness of transversality]\label{lem:open-transversal}
Let $\Sigma\subset\R^N$ be a closed set which is partitioned into finitely many $C^1$
submanifolds $\Sigma_1,\dots,\Sigma_k$ satisfying Whitney's condition \textup{(a)}: if points
$\eta^{(j)}$ of\/ $\Sigma_i$ converge to a point $\eta$ of\/ $\Sigma_{i'}$ and
$T_{\eta^{(j)}}\Sigma_i$ converge to a subspace $\vartheta$, then
$T_\eta\Sigma_{i'}\subset\vartheta$. Let $W\subset\R^a$ be open, let $K\subset W$ be compact, and
let $f_j,f:W\to\R^N$ be $C^1$ maps such that $f_j\to f$ and $Df_j\to Df$ uniformly on $K$. If
$f$ is transversal to all the $\Sigma_i$ at every point of $K$, then so is $f_j$ for all
sufficiently large $j$.
\end{lemma}

\begin{proof}
Otherwise, after passing to a subsequence, there are an index $i$ and points $p_j\in K$ with
$f_j(p_j)\in\Sigma_i$ at which $f_j$ is not transversal to $\Sigma_i$. Then there are unit
covectors $\lambda_j$ on $\R^N$ which vanish on $T_{f_j(p_j)}\Sigma_i$ and on the image of
$Df_j(p_j)$. Passing to a subsequence again, we may assume that $p_j\to p\in K$,
$\lambda_j\to\lambda$ and $T_{f_j(p_j)}\Sigma_i\to\vartheta$. Then
$f_j(p_j)\to f(p)\in\Sigma$, since $\Sigma$ is closed; let $\Sigma_{i'}$ be the stratum containing
$f(p)$. The unit covector $\lambda$ vanishes on $\vartheta$, hence on $T_{f(p)}\Sigma_{i'}$, and
on the image of $Df(p)=\lim Df_j(p_j)$. Thus $f$ is not transversal to $\Sigma_{i'}$ at $p$, a
contradiction.
\end{proof}

\subsection{Semialgebraic sets}
A subset of $\R^N$ is \emph{semialgebraic} if it is a finite union of sets defined by finitely
many polynomial equations and strict polynomial inequalities. We use the following standard
facts; see \cite[Sections~2.2 and~2.8]{BCR98}.

\begin{proposition}\label{prop:semialg}
\begin{enumerate}[label=\textup{(\alph*)},leftmargin=*]
\item Finite unions, finite intersections and complements of semialgebraic sets are
semialgebraic. The image of a semialgebraic set under a polynomial map, in particular under a
linear projection, is semialgebraic \textup{(}the Tarski--Seidenberg theorem\textup{)}. The
closure of a semialgebraic set is semialgebraic.
\item Every nonempty semialgebraic set $A$ has a dimension $\dim A\in\{0,1,\dots,N\}$ with the
following properties, in which $A'$ is also a nonempty semialgebraic set:
$\dim(A\cup A')=\max(\dim A,\dim A')$; if $A\subset A'$ then $\dim A\le\dim A'$; if the
semialgebraic set $A$ is a $C^1$ submanifold of\/ $\R^N$ of dimension $d$, then $\dim A=d$;
$\dim f(A)\le\dim A$ for every polynomial map $f$; and $\dim\overline A=\dim A$.
\end{enumerate}
\end{proposition}

The semialgebraic sets form an o-minimal structure, so the following theorem is a special
case of \cite[Theorem~2.2]{NTT14}.

\begin{theorem}[Whitney stratifications]\label{thm:whitney}
Let $A_1,\dots,A_k$ be semialgebraic subsets of\/ $\R^N$ and let $r\ge1$. There is a partition
of\/ $\R^N$ into finitely many semialgebraic sets, called strata, such that
\begin{enumerate}[label=\textup{(\roman*)},leftmargin=*]
\item every stratum is a submanifold of\/ $\R^N$ of class $C^r$;
\item every $A_i$ is a union of strata;
\item for every stratum $S$ the set $\overline S\setminus S$ is a union of strata;
\item if\/ $S,S'$ are strata with $S'\subset\overline S\setminus S$, points $x_j\in S$ converge
to $x\in S'$ and $T_{x_j}S$ converge to a subspace $\vartheta$, then $T_xS'\subset\vartheta$.
\end{enumerate}
\end{theorem}

In \cite{NTT14} property (iii) is part of the definition of a stratification, and (iv) is
Whitney's condition (a) for every pair of strata. By Proposition~\ref{prop:semialg}(b) a
stratum contained in $A_i$ has dimension at most $\dim A_i$. Property (iv) holds for an arbitrary pair of strata $S,S'$ such that points of $S$
converge to a point of $S'$: if $S'=S$ this is the continuity of the tangent spaces of a
$C^1$ submanifold, and if $S'\ne S$ then $S'$ meets $\overline S\setminus S$ and therefore
$S'\subset\overline S\setminus S$ by (iii).

\section*{AI disclosure}

All mathematical ideas and proof strategies underlying this work were conceived by the author.
OpenAI's Astra models assisted the author in resolving technical difficulties and developing
proofs of certain theorems. All proofs were independently verified by the author, who takes full
responsibility for the content and mathematical correctness of the work.

\bibliographystyle{amsalpha}
\bibliography{references}

\end{document}